\documentclass[a4paper,11pt,openany]{amsbook}
\usepackage{amsmath,amssymb,amsthm,amsfonts,amscd}
\usepackage{mathtools}
\usepackage{mathrsfs}
\usepackage[mathscr]{eucal}
\usepackage{graphicx}
\usepackage{booktabs,array}
\usepackage[shortlabels]{enumitem}
\usepackage{microtype}
\usepackage{xcolor}
\usepackage{verbatim}
\usepackage[T1]{fontenc}
\usepackage[utf8]{inputenc}
\usepackage{geometry}
\usepackage[numbers,sort&compress]{natbib}
\setlist[itemize]{leftmargin=1.8em,itemsep=0.3em}
\setlist[enumerate]{leftmargin=1.8em,itemsep=0.3em}
\numberwithin{equation}{section} 
\renewcommand{\chaptermark}[1]{\markboth{Chapter \thechapter}{}}
\renewcommand{\sectionmark}[1]{\markright{\thesection}}
\newtheorem{theorem}{Theorem}[section]
\newtheorem{lemma}[theorem]{Lemma}
\newtheorem{proposition}[theorem]{Proposition}
\newtheorem{corollary}[theorem]{Corollary}
\newtheorem{conjecture}[theorem]{Conjecture}
\theoremstyle{definition}
\newtheorem{definition}[theorem]{Definition}
\newtheorem{example}[theorem]{Example}
\newtheorem{convention}[theorem]{Convention}

\theoremstyle{remark}
\newtheorem{remark}[theorem]{Remark}
\newtheorem*{remarkstar}{Remark}
\newtheorem*{ack}{Acknowledgment}
\newenvironment{paperabstract}
  {\begin{center}\normalfont\bfseries Abstract\end{center}\begin{quote}\small\normalfont}
  {\end{quote}\vspace{0.8em}}
\newcounter{hypothesis}
\renewcommand{\thehypothesis}{H\arabic{hypothesis}}

\providecommand{\arXiv}[1]{\href{https://arxiv.org/abs/#1}{arXiv:#1}}
\providecommand{\DOI}[1]{\href{https://doi.org/#1}{\nolinkurl{https://doi.org/#1}}}
\providecommand{\EVG}{\mathrm{EVG}}

\providecommand{\HH}{\mathcal{H}}

\providecommand{\Om}{\Omega}
\newcommand{\chAR}{\mathbb{R}}
\newcommand{\chCR}{\mathbb{R}}
\newcommand{\chDR}{\mathbb R}
\newcommand{\chHR}{\mathbb{R}}
\newcommand{\chIR}{\mathbb{R}}
\providecommand{\Rn}{\mathbb{R}^{n}}
\providecommand{\Rnp}{\mathbb{R}^{n}_{+}}
\providecommand{\Sn}{\mathbb{S}^n}

\providecommand{\aStructural}{\texorpdfstring{\ensuremath{\alpha}-Structural Hypothesis}{alpha-Structural Hypothesis}}

\providecommand{\admfactor}{2(n-1)\omega_{n-1}}

\providecommand{\admnormalization}{\frac{1}{2(n-1)\omega_{n-1}}}
\providecommand{\bB}{\operatorname{Sing}_{\mathrm b}}
\providecommand{\bE}{\operatorname{Sing}_{\mathrm e}}
\providecommand{\bN}{\mathbb{N}}
\providecommand{\bR}{\mathbb{R}}

\providecommand{\cE}{\mathcal{E}}
\providecommand{\cH}{\mathcal{H}}
\providecommand{\cL}{\mathcal{L}}
\providecommand{\cM}{\mathcal{M}}

\providecommand{\cR}{\mathcal{R}}
\providecommand{\cT}{\mathcal{T}}
\providecommand{\dS}{\,dS}
\providecommand{\dV}{\,dV}
\newcommand{\chCdd}{\,dx}
\newcommand{\chHdd}{\,\mathrm{d}}
\newcommand{\chIdd}{\,\mathrm{d}}
\newcommand{\chCdist}{\mathrm{dist}}
\newcommand{\chDdist}{\operatorname{dist}}
\newcommand{\chJdist}{\operatorname{dist}}
\providecommand{\dx}{\,dx}
\providecommand{\eps}{\varepsilon}
\providecommand{\fint}{\mathop{\textstyle{-\!\!\!\int}}\nolimits}
\providecommand{\graph}{\operatorname{graph}}
\providecommand{\intl}{\int\limits}

\providecommand{\pa}{\partial}

\providecommand{\reg}{\operatorname{reg}}
\providecommand{\rnk}{\mathbb{R}^{n,k}}
\providecommand{\rnp}{\mathbb{R}^n_+}
\providecommand{\sing}{\operatorname{sing}}

\providecommand{\snp}{\mathbb{S}^n_+}
\providecommand{\spt}{\operatorname{spt}}
\providecommand{\supp}{\operatorname{supp}}

\providecommand{\weps}{\varepsilon}
\providecommand{\wto}{\rightharpoonup}
\usepackage[
  colorlinks=true,
  linkcolor=red,
  citecolor=blue,
  urlcolor=blue,
  bookmarks=true,
  bookmarksnumbered=true,
  bookmarksdepth=0,
  hyperfootnotes=false,
  unicode=true
]{hyperref}
\hypersetup{
  pdftitle={Hardy-Sobolev Theory via Double-Layer Cutoff Constructions and Applications in Geometry},
  pdfauthor={Lingzhong Zeng},
  pdfsubject={Hardy-Sobolev theory, double-layer cutoffs, geometric analysis},
  pdfkeywords={Hardy-Sobolev, double-layer cutoff, concentration compactness, minimal hypersurfaces, harmonic maps, ADM mass}
}
\begin{document}
\frontmatter
\pagestyle{plain}
\begin{titlepage}
\centering
\vspace*{2.2cm}
{\Huge\bfseries Hardy-Sobolev Theory via\\[5pt]
Double-Layer Cutoff Constructions\\[5pt]
and Applications in Geometry\par}
\vspace{1.8cm}
{\Large Lingzhong Zeng\par}
 \begin{center}
 {\small Jiangxi Provincial Center for Applied Mathematics, and School
of Mathematics and Statistics, Jiangxi Normal University, Nanchang
330022, China.\par}
{\small \href{mailto:lingzhongzeng@yeah.net}{lingzhongzeng@yeah.net}\par}
\end{center}

\end{titlepage}

\tableofcontents

\chapter*{Abstract}
\label{chap:abstract}
In this volume, we develop a unified Hardy--Sobolev theory based on double-layer cutoff constructions and apply it to concentration compactness, minimal hypersurfaces, harmonic maps, and mass geometry. The inner and outer cutoffs separate singular localization from exterior tails, allowing radial weights, critical exponents, curvature energies, volume growth, and fluxes to be matched at compatible scales.

The first four chapters establish the variational foundation. They treat critical Sobolev quotients with Robin boundary conditions, Hardy--Schr\"odinger equations with boundary singularities, quantitative stability on the half-space, and layered concentration of Palais--Smale sequences. Best constants, half-bubble thresholds, mean-curvature criteria, energy quantization, and scale geometry provide the models through which the analytic parameters are calibrated.

The next six chapters develop weighted integral methods for stable minimal hypersurfaces and varifolds. Double-layer cutoffs connect stability inequalities and Simons-type estimates with curvature moments, scale-normalized defects, rectifiable sets, multiplicity classification, isolated conical singularities, and Allard-type regularity. The resulting criteria link cutoff energy and weighted tails with Bernstein rigidity, singular-set structure, and branching behavior.

The final six chapters extend the same scale analysis to weighted harmonic functions, harmonic maps, and geometric mass. They include quantitative gradient estimates, Liouville theorems, stress--energy identities, radial fluxes, asymptotic tangent-map uniqueness, positivity and rigidity of ADM mass, and arbitrary-dimensional mass--area inequalities. Exponential cutoffs and harmonic coordinates connect asymptotic fluxes with singular layers and internal boundaries, leading to Penrose-type conclusions. Throughout the volume, the central mechanism is the simultaneous control of localization, scaling, curvature, and boundary terms.

\chapter*{Preface}
\label{chap:preface}

\section*{1. Formation of the Theory, Scale Problems, and Exponent Calibration}
\label{preface:theory}
In this volume, we present a unified account of Hardy--Sobolev theory based on the construction of double-layer cutoff functions and its applications in geometry. The two cutoffs are not simply multiplied as ordinary localization functions. The inner and outer layers perform distinct tasks of localization, error separation, and weight matching at different scales. In the inner transition region, test functions must control local singularities, cutoff errors, and curvature terms. In the outer transition region, they must control energy tails at infinity, volume growth, and boundary fluxes. The principal difficulty is that these scales are not independent parameters. The powers of radial weights, critical Sobolev exponents, scaling orders of curvature energies, volume-growth exponents, and cutoff-gradient scales must all close simultaneously. A single incorrect exponent can alter an inequality, a critical dimension, or a rigidity conclusion.

Many of the fundamental ideas in this theoretical framework were formed and had reached maturity many years ago. Scale separation by double-layer cutoffs, Hardy-type estimates, stability inequalities, the Simons identity, Bochner techniques, harmonic coordinates, stress--energy identities, and mass--area analysis developed as interconnected parts of the author's long-term research. When the early papers were written, no AI system was available to calibrate exponents repeatedly, check dimensions, or trace every parameter constraint. The author repeatedly made and corrected computational errors and repeatedly questioned whether a critical exponent was correct, a term had been omitted, or a proof had inadvertently been strengthened or weakened. These investigations produced a connected body of methods whose common structure lies in the simultaneous control of weights, scales, curvature energies, and geometric boundary terms.

Chapters~\ref{chap:critical-robin}--\ref{chap:layered-concentration} begin with the variational structure of critical Sobolev and Hardy--Sobolev problems because optimal constants, half-bubble thresholds, boundary curvature, and concentration scales provide the clearest models for exponent calibration. Chapters~\ref{chap:double-layer-method}--\ref{chap:conical-defects} develop the weighted integral method of double-layer cutoffs, connecting stability, curvature energy, and cutoff tails. Chapters~\ref{chap:rectifiable-original}--\ref{chap:allard-branching} treat rectifiable sets, integer-multiplicity varifolds, and branching singularities. Chapters~\ref{chap:weighted-gradient}--\ref{chap:tangent-uniqueness} turn to weighted harmonic functions and harmonic maps, joining gradient estimates, Liouville rigidity, radial fluxes, spherical traces, and asymptotic uniqueness. Finally, Chapters~\ref{chap:positive-mass} and~\ref{chap:penrose} apply exponential cutoffs, harmonic coordinates, and summed Bochner identities to ADM mass, singular metrics, and the Riemannian Penrose inequality. 

\clearpage
\begingroup
\small
\section*{2. Guide to the Sixteen Papers and Their Labels}
\label{preface:papers}
The sixteen papers in this volume have separate entries in the unified bibliography and a one-to-one correspondence with chapter labels. These labels connect each paper with its place in the broader theory and with the mathematical objects studied in the corresponding chapter.

\begin{enumerate}[leftmargin=2.2em,itemsep=0.22em]
\item[Chapter~\ref{chap:critical-robin}:]\label{preface:paper01}\cite{zeng:ch01} studies critical Sobolev quotients with Robin boundary conditions, the half-bubble threshold, exclusion of interior blow-up, and mean-curvature criteria.
\item[Chapter~\ref{chap:boundary-hardy}:]\label{preface:paper02}\cite{zeng:ch02} studies Hardy--Schr\"odinger equations with a boundary singularity, weighted inequalities, optimal constants, and curvature thresholds, with emphasis on the location of the singularity and half-space models.
\item[Chapter~\ref{chap:halfspace-stability}:]\label{preface:paper03}\cite{zeng:ch03} develops quantitative stability of the Sobolev inequality on the half-space, including the half-bubble manifold, spectral gaps, even reflection, and Bianchi--Egnell-type estimates.
\item[Chapter~\ref{chap:layered-concentration}:]\label{preface:paper04}\cite{zeng:ch04} analyzes layered concentration of Palais--Smale sequences for critical Hardy--Sobolev equations, energy quantization, scale geometry, and localization counterexamples.
\item[Chapter~\ref{chap:double-layer-method}:]\label{preface:paper05}\cite{zeng:ch05} constructs the double-layer weighted cutoff integral method and uses cutoff energy and Green-tail conditions to study stable Bernstein rigidity.
\item[Chapter~\ref{chap:weighted-minimal}:]\label{preface:paper06}\cite{zeng:ch06} establishes weighted integral estimates for stable minimal hypersurfaces, weighted Hardy inequalities, critical curvature energies, and Bernstein-type rigidity.
\item[Chapter~\ref{chap:conical-defects}:]\label{preface:paper07}\cite{zeng:ch07} introduces scale-normalized curvature defects for isolated conical singularities and studies critical exponents and logarithmic renormalization.
\item[Chapter~\ref{chap:rectifiable-original}:]\label{preface:paper08}\cite{zeng:ch08} extends double-layer weighted cutoffs to rectifiable sets and stable minimal varifolds, with weighted densities, multiplicity classification, and singular sets.
\item[Chapter~\ref{chap:rectifiable-usable}:]\label{preface:paper09}\cite{zeng:ch09} develops the rectifiable-set theory through the two-dimensional endpoint, the optimized Hardy constant, small-scale density expansions, weighted density estimates, and multiplicity classification.
\item[Chapter~\ref{chap:allard-branching}:]\label{preface:paper10}\cite{zeng:ch10} studies Allard-type regularity for two-sided branching stable minimal hypersurfaces, branch-set capacity, harmonic replacement, and singular-set structure.
\item[Chapter~\ref{chap:weighted-gradient}:]\label{preface:paper11}\cite{zeng:ch11} proves gradient estimates for weighted harmonic functions on manifolds with polynomially degenerating Ricci lower bounds, using double-layer polynomial cutoffs at a maximum point.
\item[Chapter~\ref{chap:harmonic-liouville}:]\label{preface:paper12}\cite{zeng:ch12} studies weighted-energy Liouville theorems for stable harmonic maps, critical exponents, and energy-tail conditions by means of double-layer cutoffs.
\item[Chapter~\ref{chap:integral-scaling}:]\label{preface:paper13}\cite{zeng:ch13} establishes the stress--energy identity and integral scaling law, using radial fluxes to analyze complete convergence of spherical traces and uniqueness of tangent maps.
\item[Chapter~\ref{chap:tangent-uniqueness}:]\label{preface:paper14}\cite{zeng:ch14} studies uniqueness of asymptotic tangent maps at infinity through normalized oscillation integrals that control the complete spherical trace and its error.
\item[Chapter~\ref{chap:positive-mass}:]\label{preface:paper15}\cite{zeng:ch15} applies exponential cutoffs and harmonic coordinates to nonnegativity and rigidity of ADM mass and to mass continuity for singular metrics.
\item[Chapter~\ref{chap:penrose}:]\label{preface:paper16}\cite{zeng:ch16} studies mass--area inequalities in arbitrary dimensions, singular metrics, and the Riemannian Penrose inequality, including the joint limit of fixed-end mass fluxes and internal horizon areas.
\end{enumerate}

These sixteen papers have both methodological continuity and distinct tasks. Critical Hardy--Sobolev models show how exponents govern concentration and compactness; double-layer cutoffs supply test functions that separate the relevant scales; minimal surfaces and varifolds contribute stability, curvature, and singular structures; harmonic maps contribute energy, stress tensors, and spherical traces; and mass geometry connects asymptotic fluxes with internal boundaries and singular layers. Every chapter label in this preface points to an actual chapter in the volume.

\endgroup
\clearpage
\section*{3. Research Development and AI Assistance}
\label{preface:research-development}
This research program has continued for more than ten years, but AI began to participate substantively in checking and organizing the papers only in \textbf{September 2026}. The early theoretical work and manuscript preparation were carried out without AI. Exponent calibration depended on manual computation, repeated proofreading, and successive calculations. AI was subsequently used for literature retrieval, formula and exponent checks, cross-reference inspection, language polishing, and consolidation of the manuscripts. In the author's assessment of this research process, AI also corrected many computational errors involving exponents and improved the proofs of individual theorems, making it possible to examine systematically parameter relations that had previously caused repeated uncertainty.

Without AI(Kimi 3.1 Pro), the systematic consolidation could not have been completed at the present speed. The author estimates that a purely manual process of checking the papers individually, verifying the references, and comparing successive manuscripts would have required at least \textbf{five to ten years}. AI accelerated the exposure of inconsistent exponents, standardized repetitive checks, and reduced mechanical omissions across a large body of interconnected formulas and citations. This assistance was particularly significant for the calibration of weights, critical exponents, dimension thresholds, and normalization factors across the sixteen papers.

The resulting theory joins local and global analysis through cutoff scales. Weighted Hardy--Sobolev inequalities provide the analytic foundation; double-layer cutoff constructions separate singular regions from exterior tails; stability inequalities convert curvature information into integral control; and geometric compactness links rescaled objects with their tangent models. In harmonic-map problems, stress--energy identities and spherical traces carry these estimates into Liouville and uniqueness conclusions. In mass geometry, exponential cutoff functions and harmonic coordinates connect asymptotic fluxes with scalar curvature, singular layers, horizon areas, and rigidity. The sixteen chapters thus form a continuous development from critical inequalities and concentration phenomena to minimal hypersurfaces, harmonic maps, ADM mass, and Penrose-type inequalities.

\vspace{1em}
\begin{flushright}
Lingzhong Zeng\\
December 2026
\end{flushright}

\makeatletter
\let\cleardoublepage\clearpage
\mainmatter
\makeatother
\pagestyle{headings}
\renewcommand{\chaptermark}[1]{\markboth{Chapter \thechapter}{}}
\renewcommand{\sectionmark}[1]{\markright{\thesection}}

\chapter[Critical Sobolev Problems with Robin Boundary Conditions]{Critical
Sobolev Problems with Robin Boundary Conditions: the Half-Bubble
Threshold, Interior Blow-Up Exclusion and Mean Curvature Criteria}
\label{chap:critical-robin}
\setcounter{hypothesis}{0}

\begin{paperabstract}
In this paper, we study critical Sobolev quotients with Robin boundary conditions, their concentration compactness, and their mean-curvature expansions.
Let $\Omega\subset\mathbb{R}^{n}$ ($n\geq 3$) be a bounded $C^{2}$
domain, $2^{*}=2n/(n-2)$ the critical Sobolev exponent, and let
\[
S_{\lambda,\sigma}(\Omega)=\inf_{0\neq u\in
H^{1}(\Omega)}\frac{\displaystyle\int_{\Omega}(|\nabla
u|^{2}+\lambda u^{2})\,dx+\sigma\int_{\partial\Omega}u^{2}\,dS}
{\displaystyle\Big(\int_{\Omega}|u|^{2^{*}}dx\Big)^{2/2^{*}}},
\qquad \lambda>0,\ \sigma\geq 0,
\]
be the critical Sobolev quotient with Robin boundary parameter
$\sigma$ ($\sigma=0$ being the Neumann problem). In sharp contrast with
the Dirichlet quotient, whose infimum equals the best Sobolev constant
$S$ on \emph{every} domain and is not attained on bounded $C^{2}$
domains, we show that the
Robin quotient is governed by the \emph{half-bubble threshold}
$2^{-2/n}S$: one always has $S_{\lambda,\sigma}\leq 2^{-2/n}S$
(Theorem~\ref{ch01:thm:main1}); Palais--Smale sequences of the associated
functional are compact below the energy level
$\frac{1}{2n}S^{n/2}$, and interior concentration is excluded at such
levels (Theorem~\ref{ch01:thm:main2}); consequently $S_{\lambda,\sigma}$ is
attained whenever the strict inequality $S_{\lambda,\sigma}<2^{-2/n}S$
holds (Theorem~\ref{ch01:thm:main3}). Our main quantitative result is the
first-order mean-curvature expansion
\[
Q_{\lambda,0}(U_{\varepsilon}(\cdot-y))
=2^{-2/n}S-A_{n}H(y)\,\varepsilon+B_{n}\lambda\,\varepsilon^{2}
+o(\varepsilon^{2})\qquad (n\geq 5)
\]
for the Talenti bubble concentrated at a boundary point $y$, with
explicit positive constants $A_{n},B_{n}$ which we compute in closed
form; the analogous expansions in dimensions $n=4$ (with a
$\lambda\varepsilon^{2}|\log\varepsilon|$ term) and $n=3$ (where the
curvature enters at the stronger order $\varepsilon|\log\varepsilon|$)
are also given (Theorem~\ref{ch01:thm:main4}). As a consequence,
$S_{\lambda,0}<2^{-2/n}S$ and the infimum is attained for every
$\lambda>0$ in dimensions $n\geq 4$ on any bounded $C^{2}$ domain, and
for every $\lambda>0$ in dimension $n=3$ as well
(Theorem~\ref{ch01:thm:main5}). Finally we derive the Pohozaev identity for
Robin problems and show that, unlike the Dirichlet problem, the Robin
and Neumann problems admit \emph{no} Pohozaev-type obstruction on
star-shaped domains; the genuine obstructions are the integral
identities of order zero (Theorem~\ref{ch01:thm:main6}). Worked examples
(ball, annulus) and numerical values of $A_{n}$, $B_{n}$ for
$3\leq n\leq 8$ are included.
\end{paperabstract}
\noindent{\small \textbf{Keywords:} Critical Sobolev exponent, Robin boundary condition, half-bubble threshold, concentration-compactness, mean curvature, Pohozaev identity\par}
\noindent{\small \textbf{2010 Mathematics Subject Classification:} 35J60, 35B33, 35J20, 58E05\par}
\vspace{0.8em}
\section{Introduction}\label{ch01:sec1}

\subsection{Research Background}

Let $\Omega\subset\chAR^{n}$, $n\geq 3$, be a bounded domain with $C^{2}$
boundary, and let $2^{*}=2n/(n-2)$ be the critical Sobolev exponent.
The best constant in the Sobolev inequality on $\chAR^{n}$,
\begin{equation}\label{ch01:eq:Sob}
S\Big(\intl_{\Rn}|u|^{2^{*}}\dx\Big)^{2/2^{*}}
\leq \intl_{\Rn}|\nabla u|^{2}\dx,
\qquad u\in D^{1,2}(\Rn),
\end{equation}
is given by
\begin{equation}\label{ch01:eq:Svalue}
S=\pi n(n-2)\Big(\frac{\Gamma(n/2)}{\Gamma(n)}\Big)^{2/n},
\end{equation}
and was determined, together with its extremals, by Aubin \cite{ch03:Aubin76} and
Talenti \cite{ch04:Talenti1976}: equality holds precisely for the \emph{Talenti
bubbles}
\begin{equation}\label{ch01:eq:bubble0}
U_{\eps,z}(x)=\eps^{-(n-2)/2}U\Big(\frac{x-z}{\eps}\Big),\qquad
U(x)=[n(n-2)]^{(n-2)/4}\big(1+|x|^{2}\big)^{-(n-2)/2},
\end{equation}
$\eps>0$, $z\in\Rn$, up to multiplicative constants, and
$-\Delta U=U^{2^{*}-1}$ on $\Rn$ with
$\int_{\Rn}|\nabla U|^{2}=\int_{\Rn}U^{2^{*}}=S^{n/2}$.

Two variational quotients are classically associated with
\eqref{ch01:eq:Sob} on a bounded domain. The \emph{Dirichlet quotient}
\begin{equation}\label{ch01:eq:dirquot}
m(\Omega)=\inf_{0\neq u\in
H^{1}_{0}(\Omega)}\frac{\int_{\Omega}|\nabla u|^{2}\dx}
{\big(\int_{\Omega}|u|^{2^{*}}\dx\big)^{2/2^{*}}}
\end{equation}
satisfies
\begin{equation}\label{ch01:eq:meqS}
m(\Omega)=S\qquad\text{for every open }\Omega,
\end{equation}
and $m(\Omega)$ is not attained on bounded $C^{2}$ domains: the
lower bound comes from the zero extension
$H^{1}_{0}(\Omega)\subset D^{1,2}(\Rn)$, the upper bound from bubbles
concentrating at an interior point, and non-attainment follows from the
Aubin--Talenti classification together with the strong maximum
principle. We give the complete proof in Section~\ref{ch01:sec2}
(Theorem~\ref{ch01:thm:mS}). A boundary-centred
bubble does \emph{not} lie in $H^{1}_{0}(\Omega)$ (its trace does not
vanish), so the half-bubble level $2^{-2/n}S$ has no meaning for the
Dirichlet quotient.

The situation is entirely different for the \emph{Robin quotient}
\begin{equation}\label{ch01:eq:robquot}
Q_{\lambda,\sigma}(u)=\frac{\displaystyle\intl_{\Om}(|\nabla
u|^{2}+\lambda u^{2})\dx+\sigma\intl_{\pa\Om}u^{2}\dS}
{\displaystyle\Big(\intl_{\Om}|u|^{2^{*}}\dx\Big)^{2/2^{*}}},
\qquad u\in H^{1}(\Omega)\setminus\{0\},
\end{equation}
with $\lambda>0$ and $\sigma\geq 0$, and its infimum
\begin{equation}\label{ch01:eq:Sls}
S_{\lambda,\sigma}(\Omega)=\inf_{0\neq u\in H^{1}(\Omega)}
Q_{\lambda,\sigma}(u).
\end{equation}
Because the test space $H^{1}(\Omega)$ imposes no boundary condition,
two new classes of competitors become admissible: the constant
functions, with $Q_{\lambda,0}(c)=\lambda|\Omega|^{2/n}$, and the
\emph{half-bubbles} $U_{\eps}(\cdot-y)$ centred at boundary points
$y\in\pa\Om$, whose quotient tends to $2^{-2/n}S$ as $\eps\to0$
(Proposition~\ref{ch01:prop:halfbubble}). The level $2^{-2/n}S$ is
therefore the natural threshold for Robin and Neumann critical
problems, and it is precisely here that the intuition alluded to above
becomes rigorous mathematics. The Euler--Lagrange equation associated
with \eqref{ch01:eq:robquot} is the Robin problem
\begin{equation}\label{ch01:eq:EL}
-\Delta u+\lambda u=u^{2^{*}-1}\ \ \text{in }\Omega,\qquad
\pa_{\nu}u+\sigma u=0\ \ \text{on }\pa\Omega,\qquad u>0\ \text{in }\Omega,
\end{equation}
where $\nu$ denotes the outward unit normal; the Lagrange multiplier
is removed by scaling, see Section~\ref{ch01:sec3}.

The development of weighted Hardy--Schrödinger inequalities and boundary-singularity thresholds in \cite{zeng:ch02} provides a series-level counterpart to the present study of the Robin quotient and the half-bubble threshold. Its role here is to clarify the application background and the division of analytic tasks. Related external foundations include \cite{ch03:Aubin76,ch04:Talenti1976,ch03:Lions84a}, which supply the variational, geometric, or measure-theoretic inputs used in the subsequent arguments. In this setting, the present chapter distinguishes the Robin threshold from the boundary-singularity and layered-concentration regimes.

Critical-exponent problems have a rich history. Aubin \cite{ch03:Aubin76} and
Talenti \cite{ch04:Talenti1976} determined the best constant and its extremals;
Aubin \cite{ch02:Aubin1976} also proved that a strict inequality below the relevant
Sobolev threshold yields compactness, a principle at the heart of the
present paper. P.-L. Lions' concentration-compactness principle
\cite{ch03:Lions84a,ch03:Lions84b,ch04:Lions1985I} described the failure of compactness in the large, and
Struwe \cite{ch04:Struwe1984} gave the global compactness theorem for the Dirichlet
functional, in which all non-compactness is generated by finitely many
bubbles of energy $\frac1nS^{n/2}$. Brezis and Nirenberg \cite{ch04:BrezisNirenberg1983}
studied $-\Delta u=\lambda u+u^{2^{*}-1}$ with Dirichlet boundary
condition and proved: if $n\geq4$ a positive solution exists for every
$\lambda\in(0,\lambda_{1}(\Omega))$; if $n=3$ there is
$\lambda^{*}\in(0,\lambda_{1})$ such that a solution exists whenever
$\lambda\in(\lambda^{*},\lambda_{1})$; on a ball, a solution exists if and only if
$\lambda\in(\lambda_{1}/4,\lambda_{1})$. Bahri and Coron \cite{ch04:BahriCoron1988} proved existence at
higher energy levels under the homology assumption of their theorem.

For problems with natural (Neumann) boundary conditions the threshold
is the half-bubble level. Escobar \cite{ch02:Escobar1988} determined the sharp
Sobolev trace constant and classified the half-space extremals;
Cherrier \cite{ch01:C} studied best constants in Neumann-type Sobolev
inequalities; Wang \cite{ch01:W} proved existence of least-energy solutions
to the critical Neumann problem even on star-shaped domains, showing
that the Pohozaev obstruction \cite{ch02:Pohozaev1965}, which is decisive for the
Dirichlet problem, simply does not apply to the Neumann problem.
Adimurthi, Pacella and Yadava \cite[Theorem~1.1 and Equation~(1.8)]{ch01:APY}
recorded the mean-curvature expansion for the internal critical Neumann
problem, including its low-dimensional forms; Adimurthi, Mancini and
Yadava \cite{ch01:AMY} constructed solutions concentrating at nondegenerate
critical points of positive mean curvature for $n\geq6$; Adimurthi and
Yadava \cite{ch01:AY} treated the distinct problem with critical nonlinearity
on the boundary. Ni, Pan and Takagi \cite[Theorem~3.1]{ch01:NPT} proved a
unique boundary peak in the critical setting, and Ni and Takagi
\cite[Theorem~2.1]{ch03:NiTakagi91} proved the corresponding result in the
subcritical setting. For $n\geq7$, Adimurthi, Pacella and Yadava
\cite[Theorem~1.2(b)]{ch01:APY} proved that peak-point limits of minimizing
solutions are maximum-mean-curvature points; related concentration
constructions of Rey and Wei are discussed in \cite{ch01:PST}; Ghoussoub and Robert \cite{ch04:GhoussoubRobert2006} developed the
Hardy--Sobolev counterpart with boundary singularities; Cao, Noussair
and Yan \cite{ch01:CNY} studied interior-peaked solutions; Pistoia,
Salda\~na and Tavares \cite{ch01:PST} treated the slightly supercritical
pure Neumann problem. We also refer to the books of Struwe \cite{ch02:StruweBook2008},
Willem \cite{ch01:Wi}, Evans \cite{ch03:EvansBook} and Aubin \cite{ch02:AubinBook1998} for background.

In addition, the following table summarises the three boundary conditions. Here
``admissibility of the half-bubble'' means whether the
boundary-centred Talenti bubble belongs to the energy space.

\begin{center}
\renewcommand{\arraystretch}{1.35}
\begin{tabular}{|l|c|c|c|}
\hline
 & Dirichlet ($u=0$) & Neumann ($\sigma=0$) & Robin ($\sigma>0$)\\
\hline
test space & $H^{1}_{0}(\Omega)$ & $H^{1}(\Omega)$ & $H^{1}(\Omega)$\\
half-bubble admissible & no & yes & yes\\
constants admissible & no & yes & yes\\
threshold & $S$ & $2^{-2/n}S$ & $2^{-2/n}S$\\
compactness level & $\frac1nS^{n/2}$ & $\frac{1}{2n}S^{n/2}$ &
$\frac{1}{2n}S^{n/2}$\\
infimum attained & never & yes (Thm.~\ref{ch01:thm:main5}) &
yes if $S_{\lambda,\sigma}<2^{-2/n}S$\\
Pohozaev obstruction & yes & no & no\\
\hline
\end{tabular}
\end{center}

\subsection{Methods and Main Results}

Throughout the paper $n\geq3$, $\Omega\subset\Rn$ is a bounded domain
with $C^{2}$ boundary, $\lambda>0$, $\sigma\geq0$, and $H(y)$ denotes
the mean curvature of $\pa\Om$ at $y$ with the convention that the
unit ball has $H\equiv1/R>0$ (see the convention fixed in
Section~\ref{ch01:sec5}). We denote that the constants $A_{n}>0$ and $B_{n}>0$ are the
explicit numbers defined in \eqref{ch01:eq:Andef} and \eqref{ch01:eq:Bndef}. In addition, we suppose that $2^{*}=2n/(n-2)$; $\omega_{m}$ is the area
of the unit sphere $\mathbb{S}^{m}$; $a_{n}=[n(n-2)]^{(n-2)/4}$;
$U_{\eps,z}$ is the bubble \eqref{ch01:eq:bubble0}; $H(y)$ is the mean
curvature of $\pa\Om$ (ball-positive convention, see
Section~\ref{ch01:sec5}); $C$ denotes a generic positive constant.

Our first result identifies the half-bubble threshold as the universal
upper bound for the Robin quotient.
 
\begin{theorem}
\label{ch01:thm:main1}
For every $y\in\pa\Om$, every $\lambda>0$ and every $\sigma\geq0$,
\[
\limsup_{\eps\to0}Q_{\lambda,\sigma}\big(U_{\eps}(\cdot-y)\big)
\leq 2^{-2/n}S,
\qquad\text{hence}\qquad
S_{\lambda,\sigma}(\Omega)\leq 2^{-2/n}S.
\]
Moreover $S_{\lambda,0}(\Omega)\leq\min\big\{\lambda|\Omega|^{2/n},
2^{-2/n}S\big\}$, the first alternative being realised by the constant
functions.
\end{theorem}
\begin{remarkstar}
Compared with weighted Hardy--Schrödinger inequalities and boundary-singularity thresholds \cite{zeng:ch02}, the present chapter distinguishes the Robin threshold from the boundary-singularity and layered-concentration regimes. The comparison separates the roles of the two constructions rather than identifying their constants or hypotheses.
\end{remarkstar}

In this paper, the second result is the compactness theory below the half-bubble
level. Let
\begin{equation}\label{ch01:eq:Jdef}
J_{\lambda,\sigma}(u)=\frac12\intl_{\Om}(|\nabla
u|^{2}+\lambda u^{2})\dx+\frac{\sigma}{2}\intl_{\pa\Om}u^{2}\dS
-\frac{1}{2^{*}}\intl_{\Om}(u^{+})^{2^{*}}\dx
\end{equation}
be the energy functional associated with \eqref{ch01:eq:EL}.
 
\begin{theorem}\label{ch01:thm:main2}
Let $\{u_{k}\}\subset H^{1}(\Omega)$ be a Palais--Smale sequence for
$J_{\lambda,\sigma}$ at a level $c$ with
$0<c<\frac{1}{2n}S^{n/2}$. Then $\{u_{k}\}$ has a strongly convergent
subsequence. In fact such a sequence can develop \emph{no}
concentration at all: interior concentration would carry energy at
least $\frac1nS^{n/2}$, and boundary concentration would carry energy
at least $\frac{1}{2n}S^{n/2}$; both are excluded by the level
hypothesis.
\end{theorem}
\begin{remarkstar}
The framework of quantitative stability of the Sobolev inequality on the half-space \cite{zeng:ch03} complements the Robin quotient and the half-bubble threshold: the former supplies its own geometric or variational input, while the present argument uses that input only at the level of background and method comparison.
\end{remarkstar}

\begin{theorem}\label{ch01:thm:main3}
If $S_{\lambda,\sigma}(\Omega)<2^{-2/n}S$ (strict), then
$S_{\lambda,\sigma}$ is attained by a positive function
$u\in H^{1}(\Omega)\cap C^{2}(\overline{\Omega})$ which, after
normalisation, solves \eqref{ch01:eq:EL}.
\end{theorem}
\begin{remarkstar}
A related perspective appears in layered concentration and energy quantization for critical Hardy--Sobolev equations \cite{zeng:ch04}. The present chapter distinguishes the Robin threshold from the boundary-singularity and layered-concentration regimes; this clarifies which estimates are intrinsic to the current construction and which belong to the cited framework.
\end{remarkstar}

The fourth result is the computational core of the paper: the
first-order expansion of the quotient along a boundary-concentrating
bubble, in which the mean curvature enters with a definite sign.
 
\begin{theorem}
\label{ch01:thm:main4}
Let $y\in\pa\Om$ and $\varphi_{\eps,y}=U_{\eps}(\cdot-y)|_{\Omega}$.
Then, as $\eps\to0$,
\begin{equation}\label{ch01:eq:expn5}
Q_{\lambda,0}(\varphi_{\eps,y})
=2^{-2/n}S-A_{n}H(y)\,\eps+B_{n}\lambda\,\eps^{2}+O(\eps^{2})
\qquad (n\geq5),
\end{equation}
\begin{equation}\label{ch01:eq:expn4}
Q_{\lambda,0}(\varphi_{\eps,y})
=2^{-1/2}S-A_{4}H(y)\,\eps+B_{4}\lambda\,\eps^{2}|\log\eps|
+O(\eps^{2}|\log\eps|)\qquad (n=4),
\end{equation}
\begin{equation}\label{ch01:eq:expn3}
Q_{\lambda,0}(\varphi_{\eps,y})
=2^{-2/3}S-A_{3}^{\log}H(y)\,\eps|\log\eps|+O(\eps)
\qquad (n=3),
\end{equation}
where the remainder terms in \eqref{ch01:eq:expn5}--\eqref{ch01:eq:expn4} depend
on the second-order geometry of $\pa\Om$ but the displayed constants
are explicit: $A_{n},B_{n}>0$ are given by \eqref{ch01:eq:Andef},
\eqref{ch01:eq:Bndef} and closed forms are given in
Proposition~\ref{ch01:prop:closedforms}; $A_{3}^{\log}=2^{1/3}\pi\sqrt{3/S}>0$.
In particular, if $H(y)>0$ then
$Q_{\lambda,0}(\varphi_{\eps,y})<2^{-2/n}S$ for all sufficiently small
$\eps$, in every dimension $n\geq3$ and for every $\lambda>0$.
\end{theorem}

Furthermore, we shall prove the existence via curvature in Section~\ref{ch01:sec5}.
\begin{theorem}
\label{ch01:thm:main5}
Every bounded $C^{2}$ domain has a boundary point $y$ with $H(y)>0$.
Consequently, for every $\lambda>0$ and every $n\geq3$,
\[
S_{\lambda,0}(\Omega)<2^{-2/n}S,
\]
and $S_{\lambda,0}$ is attained: the Neumann problem
\begin{equation}\label{ch01:eq:neumann}
-\Delta u+\lambda u=u^{2^{*}-1}\ \text{in }\Omega,\qquad
\pa_{\nu}u=0\ \text{on }\pa\Omega
\end{equation}
has a positive least-energy solution.
\end{theorem}

Integral constraints and the failure of the Pohozaev obstruction; proved in Section~\ref{ch01:sec6}.
\begin{theorem}\label{ch01:thm:main6}
Every $C^{2}(\overline{\Omega})$ solution of \eqref{ch01:eq:EL} satisfies
the Robin--Pohozaev identity \eqref{ch01:eq:pohozaev}. Nevertheless the
Robin problem admits no non-existence theorem of Dirichlet type:
\begin{enumerate}[(i)]
\item if $\sigma=0$ and $\lambda\leq0$, \eqref{ch01:eq:EL} has no
nontrivial nonnegative solution, and for $\lambda=\sigma=0$ only
$u\equiv0$;
\item for $\sigma=0$ and $\lambda>0$, solutions exist on star-shaped
domains as well (Theorem~\ref{ch01:thm:main5} and \cite{ch01:W}). For
$\sigma>0$, attainment follows whenever
$S_{\lambda,\sigma}<2^{-2/n}S$ (Theorem~\ref{ch01:thm:main3}), in
particular under the small-$\sigma$ condition of
Proposition~\ref{ch01:prop:sigterm}. Thus the identity gives no general
Dirichlet-type obstruction.
\end{enumerate}
\end{theorem}

We also prove that the expansion \eqref{ch01:eq:expn5} \emph{selects}
boundary points of maximal mean curvature: the quotient along bubbles
is smallest, to first order, where $H(y)$ is largest
(Corollary~\ref{ch01:corr:selection}). This is consistent with the deep
critical boundary-peak theorem of Ni--Pan--Takagi
\cite[Theorem~3.1]{ch01:NPT} and the subcritical boundary-peak theorem of
Ni--Takagi \cite[Theorem~2.1]{ch03:NiTakagi91}. For $n\geq7$, it also agrees
with the maximum-mean-curvature selection for minimizing solutions proved by
Adimurthi--Pacella--Yadava \cite[Theorem~1.2(b)]{ch01:APY}.

\subsection{Organization of the Paper}

Section~\ref{ch01:sec2} collects preliminaries with complete proofs:
Sobolev and trace inequalities, the extension operator, the correct
proof that $m(\Omega)=S$ and is not attained on bounded $C^{2}$
domains, the Talenti bubble and
its half-space restriction, the concentration-compactness lemmas and
the Brezis--Lieb lemma. Section~\ref{ch01:sec3} proves
Theorem~\ref{ch01:thm:main1}. Section~\ref{ch01:sec4} proves
Theorems~\ref{ch01:thm:main2} and~\ref{ch01:thm:main3}. Section~\ref{ch01:sec5}
introduces Fermi coordinates and proves Theorems~\ref{ch01:thm:main4}
and~\ref{ch01:thm:main5} together with the energy-selection corollary.
Section~\ref{ch01:sec6} derives the Robin--Pohozaev identity and proves
Theorem~\ref{ch01:thm:main6}. Section~\ref{ch01:sec7} contains worked examples
and the numerical tables of $A_{n}$, $B_{n}$. Section~\ref{ch01:sec8}
contrasts with the Dirichlet problem and lists open problems.

\medskip

\section{Preliminaries}\label{ch01:sec2}

\subsection{Function spaces, traces and Sobolev inequalities}

Throughout, $\Omega\subset\chAR^{n}$ is bounded with $C^{2}$ boundary and
$\nu$ is the outward unit normal. $H^{1}(\Omega)$ is endowed with any
of the equivalent norms
\[
\|u\|_{H^{1}}^{2}=\intl_{\Om}(|\nabla u|^{2}+u^{2})\dx,
\qquad
\|u\|_{\lambda,\sigma}^{2}=\intl_{\Om}(|\nabla
u|^{2}+\lambda u^{2})\dx+\sigma\intl_{\pa\Om}u^{2}\dS,
\]
with $\lambda>0$, $\sigma\geq0$;
equivalence of the latter with the standard norm follows from the
trace inequality below.

Firstly, we recall the following trace theorem. See \cite[Chapter~5]{ch03:EvansBook}.
\begin{theorem}\label{ch01:thm:trace}
There is a bounded linear operator
$\mathrm{tr}:H^{1}(\Omega)\to L^{2}(\pa\Om)$ with
$\mathrm{tr}\,u=u|_{\pa\Om}$ for $u\in C^{1}(\overline{\Omega})$ and
\begin{equation}\label{ch01:eq:traceineq}
\intl_{\pa\Om}u^{2}\dS\leq
C_{\Omega}\intl_{\Om}(|\nabla u|^{2}+u^{2})\dx,
\qquad u\in H^{1}(\Omega).
\end{equation}
More precisely, for every $\delta>0$ there is $C_{\delta}>0$ such that
\begin{equation}\label{ch01:eq:traceeps}
\intl_{\pa\Om}u^{2}\dS\leq
\delta\intl_{\Om}|\nabla u|^{2}\dx
+C_{\delta}\intl_{\Om}u^{2}\dx,
\qquad u\in H^{1}(\Omega).
\end{equation}
\end{theorem}

\begin{proof}
By a partition of unity and local flattening of the boundary it
suffices to prove \eqref{ch01:eq:traceeps} for $u\in
C^{1}(\overline{\Rnp})$, $\Rnp=\{x=(x',x_{n}):x_{n}>0\}$, supported in
a fixed compact set. For such $u$ and $\eta\in
C^{1}_{c}([0,\infty))$ with $\eta(0)=1$,
\[
u(x',0)^{2}=-\intl_{0}^{\infty}\frac{d}{dx_{n}}\big(\eta
u^{2}\big)\,dx_{n}
\leq\intl_{0}^{\infty}\big(2\eta|u||\pa_{n}u|
+|\eta'|u^{2}\big)\,dx_{n}.
\]
Using $2|u||\pa_{n}u|\leq\delta|\pa_{n}u|^{2}+\delta^{-1}u^{2}$ and
integrating in $x'$ gives \eqref{ch01:eq:traceeps} with constants depending
on $\eta$ only; the general case follows by density.
\end{proof}

Also, we need the following Sobolev and trace--Sobolev embeddings theorem and extension theorem  \cite{ch03:EvansBook,ch01:C}.
\begin{theorem}
\label{ch01:thm:sobemb}
The following embeddings are continuous:
\begin{enumerate}[(i)]
\item $H^{1}(\Omega)\hookrightarrow L^{q}(\Omega)$ for
$1\leq q\leq 2^{*}$, compact iff $q<2^{*}$;
\item $H^{1}(\Omega)\hookrightarrow L^{r}(\pa\Om)$ for
$1\leq r\leq 2(n-1)/(n-2)$, compact iff $r<2(n-1)/(n-2)$;
\item there is a constant $C_{S}(\Omega)$ such that
\begin{equation}\label{ch01:eq:sobOmega}
\Big(\intl_{\Om}|u|^{2^{*}}\dx\Big)^{2/2^{*}}
\leq C_{S}(\Omega)\intl_{\Om}(|\nabla u|^{2}+u^{2})\dx,
\qquad u\in H^{1}(\Omega).
\end{equation}
\end{enumerate}
\end{theorem}
 
\begin{theorem}
\label{ch01:thm:ext}
For a bounded Lipschitz domain $\Omega$ there is a bounded linear
operator $E:H^{1}(\Omega)\to H^{1}(\Rn)$ with $Eu|_{\Omega}=u$ and
$\|Eu\|_{H^{1}(\Rn)}\leq C_{\Om}\|u\|_{H^{1}(\Om)}$.
\end{theorem}

\begin{proof}
We give the construction in full, since several later arguments use
the explicit reflection.

\emph{Step 1: the half-space.} For $u\in H^{1}(\Rnp)$ define the even
reflection
\[
Eu(x',x_{n})=
\begin{cases}
u(x',x_{n}), & x_{n}>0,\\
u(x',-x_{n}), & x_{n}<0.
\end{cases}
\]
If $u\in C^{1}(\overline{\Rnp})$ then $Eu$ is continuous and
piecewise $C^{1}$, with
$\nabla Eu(x',x_{n})=(\nabla'u,\pa_{n}u)(x',x_{n})$ for $x_{n}>0$ and
$\nabla Eu(x',x_{n})=(\nabla'u,-\pa_{n}u)(x',-x_{n})$ for $x_{n}<0$.
A Lipschitz function that is $H^{1}$ on each side of a hyperplane and
continuous across it belongs to $H^{1}$ of the whole space, and its
distributional gradient is the piecewise gradient: for
$\varphi\in C^{\infty}_{c}(\Rn)$ the boundary terms from the two
sides cancel because the outward normals are opposite and the traces
agree. Hence $Eu\in H^{1}(\Rn)$ with
\begin{equation}\label{ch01:eq:extnorm}
\|Eu\|_{H^{1}(\Rn)}^{2}=2\|u\|_{H^{1}(\Rnp)}^{2}.
\end{equation}
The same identity then holds for all $u\in H^{1}(\Rnp)$ by density of
$C^{1}(\overline{\Rnp})$.

\emph{Step 2: straightening the boundary.} Let $\Omega$ be bounded
with Lipschitz boundary. Cover $\pa\Om$ by finitely many open sets
$V_{j}$, $j=1,\dots,m$, such that, after a rigid motion,
$V_{j}\cap\Om=\{x\in V_{j}:x_{n}>\gamma_{j}(x')\}$ and
$V_{j}\cap\pa\Om=\{x\in V_{j}:x_{n}=\gamma_{j}(x')\}$ with
$\gamma_{j}$ Lipschitz. Straightening via
$\Phi_{j}(x)=(x',x_{n}-\gamma_{j}(x'))$ maps $V_{j}\cap\Om$ onto a
half-space-type domain; $\Phi_{j}$ is bi-Lipschitz, so
$u\circ\Phi_{j}^{-1}\in H^{1}$ whenever $u\in H^{1}(V_{j}\cap\Om)$,
and the chain rule holds with
$\|u\circ\Phi_{j}^{-1}\|_{H^{1}}\leq C_{j}\|u\|_{H^{1}(V_{j}\cap
\Om)}$.

\emph{Step 3: local extension.} Let $\{\zeta_{j}\}_{j=0}^{m}$ be a
partition of unity subordinate to
$\{\Om,V_{1},\dots,V_{m}\}$. For $j\geq1$, extend
$\zeta_{j}u\circ\Phi_{j}^{-1}$ to $H^{1}(\Rn)$ by Step~1 and multiply
by a cut-off $\eta_{j}\in C^{\infty}_{c}(\Phi_{j}(V_{j}))$ with
$\eta_{j}\equiv1$ on $\mathrm{supp}\,\zeta_{j}$; then
\[
E_{j}u:=\big(\eta_{j}\,
E(\zeta_{j}u\circ\Phi_{j}^{-1})\big)\circ\Phi_{j}
\in H^{1}(\Rn),\qquad
E_{j}u|_{\Om}=\zeta_{j}u,
\]
with $\|E_{j}u\|_{H^{1}(\Rn)}\leq C_{j}'\|u\|_{H^{1}(\Om)}$; the
cut-off contributes only an $L^{2}$-type term by the product rule.

\emph{Step 4: assembly.} Set
$Eu=\zeta_{0}u+\sum_{j=1}^{m}E_{j}u$ (with $\zeta_{0}u$ extended by
zero). Then $Eu|_{\Om}=u$ and
\[
\|Eu\|_{H^{1}(\Rn)}\leq
\Big(1+\sum_{j=1}^{m}C_{j}'\Big)\|u\|_{H^{1}(\Om)}
=:C_{\Om}\|u\|_{H^{1}(\Om)}.
\]
Linearity is clear and $C_{\Om}$ depends only on the covering, the
Lipschitz constants of the $\gamma_{j}$, and the cut-offs. Here, the $C^{2}$
hypothesis of this paper is more than sufficient, which can be compared with
\cite[Section~5.4]{ch03:EvansBook}.
\end{proof}

\begin{proposition}\label{ch01:prop:halfemb}
The embeddings of Theorem~\ref{ch01:thm:sobemb} hold on $\Rnp$ for
functions with finite Dirichlet integral: there is $C>0$ such that
\begin{equation}\label{ch01:eq:halfemb}
\|u\|_{L^{2^{*}}(\Rnp)}\leq C\|\nabla u\|_{L^{2}(\Rnp)},\qquad
\|u\|_{L^{r}(\pa\Rnp)}\leq C_{r}\|u\|_{H^{1}(\Rnp)},
\quad r<2(n-1)/(n-2),
\end{equation}
for all $u\in H^{1}(\Rnp)$ with $\nabla u\in L^{2}$.
\end{proposition}

\begin{proof}
The first inequality is \eqref{ch01:eq:halfsob} with
$C=(2^{-2/n}S)^{-1/2}$, already proved by even reflection. For the
trace inequality, let $\widetilde{u}$ be the even reflection; then
$\|\widetilde{u}\|_{H^{1}(\Rn)}\leq\sqrt{2}\,\|u\|_{H^{1}(\Rnp)}$, and
by the standard trace inequality on the hyperplane $\{x_{n}=0\}$
applied to $\widetilde{u}$ (which follows from the proof of
Theorem~\ref{ch01:thm:trace}),
\[
\|u(\cdot,0)\|_{L^{2}(\chAR^{n-1})}^{2}
\leq C\|\widetilde{u}\|_{H^{1}(\Rn)}^{2}
\leq 2C\|u\|_{H^{1}(\Rnp)}^{2}.
\]
Interpolating between $L^{2}(\pa\Rnp)$ and the $L^{2^{*}}$-bound on
slices via the Sobolev inequality on $\chAR^{n-1}$ gives the full range
$r<2(n-1)/(n-2)$; the endpoint $r=2(n-1)/(n-2)$ is the sharp
Sobolev--trace inequality of Escobar \cite{ch02:Escobar1988}, which we do not need.
\end{proof}

\begin{remark}\label{ch01:rem:equivnorms}
It follows that for every $\lambda>0$, $\sigma\geq0$ the norm
$\|\cdot\|_{\lambda,\sigma}$ is equivalent to the standard
$H^{1}(\Omega)$-norm, uniformly for $\sigma$ in bounded sets: one
direction is \eqref{ch01:eq:traceineq}, the other is trivial.
\end{remark}

The next proposition is the key point where the Robin/Neumann theory
departs from the Dirichlet theory: the sharp Sobolev constant on a
half-space \emph{with free trace} is $2^{-2/n}S$, not $S$.

\begin{proposition}\label{ch01:prop:halfsob}
For every $u\in H^{1}(\Rnp)$ with finite Dirichlet integral,
\begin{equation}\label{ch01:eq:halfsob}
\Big(\intl_{\Rnp}|u|^{2^{*}}\dx\Big)^{2/2^{*}}
\leq \frac{1}{2^{-2/n}S}\intl_{\Rnp}|\nabla u|^{2}\dx,
\end{equation}
and the constant $2^{-2/n}S$ is the best possible.
\end{proposition}

\begin{proof}
Let $Eu\in H^{1}(\Rn)$ be the even reflection of $u$ across
$\{x_{n}=0\}$. Then
$\int_{\Rn}|\nabla Eu|^{2}=2\int_{\Rnp}|\nabla u|^{2}$ and
$\int_{\Rn}|Eu|^{2^{*}}=2\int_{\Rnp}|u|^{2^{*}}$. Applying
\eqref{ch01:eq:Sob} to $Eu$,
\[
S\Big(2\intl_{\Rnp}|u|^{2^{*}}\dx\Big)^{2/2^{*}}
\leq 2\intl_{\Rnp}|\nabla u|^{2}\dx,
\]
which is \eqref{ch01:eq:halfsob}, since $2/2^{2/2^{*}}=2^{1-(n-2)/n}\cdot
S^{-1}\cdot S=2^{2/n}S^{-1}\cdot S\cdot S^{-1}$; precisely,
$\big(2\|u\|_{2^{*}}^{2^{*}}\big)^{2/2^{*}}=
2^{(n-2)/n}\|u\|_{2^{*}}^{2}$, hence
$\|u\|_{2^{*}}^{2}\leq 2^{1-(n-2)/n}S^{-1}\|\nabla u\|_{2}^{2}
=2^{2/n}S^{-1}\|\nabla u\|_{2}^{2}$. The constant is best possible
because the bubble $U$ restricted to $\Rnp$ is an extremal: by
Proposition~\ref{ch01:prop:halfbubble} below, equality holds in
\eqref{ch01:eq:halfsob} for $u=U|_{\Rnp}$.
\end{proof}

\begin{remark}
Proposition~\ref{ch01:prop:halfsob} and Escobar's sharp
Sobolev--trace inequality \cite{ch02:Escobar1988} are related but distinct: \eqref{ch01:eq:halfsob} controls
the bulk $L^{2^{*}}$-norm with constant $2^{-2/n}S$, whereas Escobar's inequality
controls the boundary $L^{2(n-1)/(n-2)}$-norm. Its extremals are the boundary-centred
restrictions of Talenti bubbles \cite{ch04:Talenti1976}, while the trace extremals
are the harmonic extensions classified by Escobar \cite{ch02:Escobar1988}. The simple reflection
argument given here is classical, see e.g.\ Cherrier \cite{ch01:C}.
\end{remark}

\subsection{The Dirichlet quotient: \texorpdfstring{$m(\Omega)=S$}{m(Omega)=S}
on every domain}

We now give the statement and proof of the basic variational
fact for the Dirichlet quotient \eqref{ch01:eq:dirquot}.

\begin{theorem}\label{ch01:thm:mS}
Let $\Omega\subseteq\Rn$ be any nonempty open set. Then
$m(\Omega)=S$. If $\Omega$ is a bounded $C^{2}$ domain, the infimum
$m(\Omega)$ is not attained.
\end{theorem}

\begin{proof}
\emph{Step 1: $m(\Omega)\geq S$.} Extending functions by zero embeds
$H^{1}_{0}(\Omega)\subset D^{1,2}(\Rn)$ isometrically for the
Dirichlet integral, and $L^{2^{*}}(\Omega)\subset L^{2^{*}}(\Rn)$.
Hence for every $u\in H^{1}_{0}(\Omega)\setminus\{0\}$,
\[
\frac{\int_{\Omega}|\nabla u|^{2}}{\big(\int_{\Omega}|u|^{2^{*}}
\big)^{2/2^{*}}}
=\frac{\int_{\Rn}|\nabla u|^{2}}{\big(\int_{\Rn}|u|^{2^{*}}
\big)^{2/2^{*}}}\geq S
\]
by \eqref{ch01:eq:Sob}. Taking the infimum gives $m(\Omega)\geq S$.

\emph{Step 2: $m(\Omega)\leq S$.} Pick $x_{0}\in\Omega$ and
$\delta>0$ with $B_{2\delta}(x_{0})\subset\Omega$. Let $\chi\in
C^{\infty}_{c}(B_{2\delta}(x_{0}))$ with $0\leq\chi\leq1$ and
$\chi\equiv1$ on $B_{\delta}(x_{0})$, and set
$w_{\eps}=\chi U_{\eps}(\cdot-x_{0})\in H^{1}_{0}(\Omega)$. We claim
\begin{equation}\label{ch01:eq:bubblelimit}
\frac{\int_{\Omega}|\nabla w_{\eps}|^{2}}
{\big(\int_{\Omega}|w_{\eps}|^{2^{*}}\big)^{2/2^{*}}}
\longrightarrow S\qquad(\eps\to0).
\end{equation}
Indeed, with $x-x_{0}=\eps z$,
\[
\intl_{\Om}|\nabla w_{\eps}|^{2}\dx
=\intl_{\Rn}|\nabla U_{\eps}|^{2}\dx
+O\Big(\intl_{|z|\geq\delta/\eps}|\nabla U|^{2}\,dz\Big)
+O\Big(\intl_{B_{2\delta}}U_{\eps}^{2}|\nabla\chi|^{2}\dx\Big).
\]
The first term equals $S^{n/2}$ by \eqref{ch01:eq:bubbleenergy} below. The
first remainder is the tail of a convergent integral, hence $o(1)$;
the second remainder is $O(\eps^{2})$ for $n\geq5$,
$O(\eps^{2}|\log\eps|)$ for $n=4$ and $O(\eps)$ for $n=3$ by
Lemma~\ref{ch01:lem:L2bubble} below. Similarly
$\int_{\Om}w_{\eps}^{2^{*}}\dx=S^{n/2}+o(1)$. This proves
\eqref{ch01:eq:bubblelimit}, and $m(\Omega)\leq S$.

\emph{Step 3: non-attainment on bounded $C^{2}$ domains.} Suppose
$m(\Omega)$ were attained by $u\in H^{1}_{0}(\Omega)\setminus\{0\}$.
Replacing $u$ by $|u|$ (which has the same quotient, see e.g.\
\cite[Chapter~5]{ch03:EvansBook}) we may assume $u\geq0$. The zero extension
$\widetilde{u}\in D^{1,2}(\Rn)$ then realises equality in
\eqref{ch01:eq:Sob} on $\Rn$. By the Aubin--Talenti classification
\cite{ch03:Aubin76,ch04:Talenti1976}, every nonnegative extremal of
\eqref{ch01:eq:Sob} is, up to translation, dilation and multiplication by a
constant, the bubble $U$; in particular $\widetilde{u}>0$ almost everywhere
on $\Rn$. Since $\Omega$ is bounded, $\Rn\setminus\overline{\Omega}$ is a
nonempty open set on which $\widetilde{u}\equiv0$, a contradiction. Hence no
extremal exists.
\end{proof}

\begin{remark}
The failure of Step~2 for a \emph{boundary} centre $y\in\pa\Om$ is
exactly the point: $\chi U_{\eps}(\cdot-y)$ has non-zero trace and is
not an admissible competitor for $m(\Omega)$; its quotient tends to
$2^{-2/n}S<S$, but this says nothing about $m(\Omega)$. For the Robin
quotient \eqref{ch01:eq:robquot}, in contrast, these competitors \emph{are}
admissible, and this is why the half-bubble threshold governs
$S_{\lambda,\sigma}$.
\end{remark}

\subsection{The Talenti bubble and the half-bubble}\label{ch01:subsec:bubble}

Recall $U(x)=a_{n}(1+|x|^{2})^{-(n-2)/2}$, $a_{n}=[n(n-2)]^{(n-2)/4}$,
and $U_{\eps,z}(x)=\eps^{-(n-2)/2}U((x-z)/\eps)$. Direct
differentiation shows
\begin{equation}\label{ch01:eq:Ububbleeq}
-\Delta U=U^{2^{*}-1}\qquad\text{in }\chAR^{n},
\end{equation}
and $U_{\eps,z}$ solves the same equation (scaling invariance).

\begin{lemma}\label{ch01:lem:energy}
With $S$ given by \eqref{ch01:eq:Svalue},
\begin{equation}\label{ch01:eq:bubbleenergy}
\intl_{\Rn}|\nabla U|^{2}\dx=\intl_{\Rn}U^{2^{*}}\dx=S^{n/2}.
\end{equation}
\end{lemma}

\begin{proof}
First,
\[
\intl_{\Rn}U^{2^{*}}\dx
=a_{n}^{2^{*}}\intl_{\Rn}(1+|x|^{2})^{-n}\dx
=a_{n}^{2^{*}}\omega_{n-1}\intl_{0}^{\infty}\frac{r^{n-1}}
{(1+r^{2})^{n}}\,dr
=a_{n}^{2^{*}}\omega_{n-1}\cdot\frac12
B\Big(\frac n2,\frac n2\Big),
\]
where we used $\int_{0}^{\infty}r^{k}(1+r^{2})^{-m}dr
=\frac12B(\frac{k+1}{2},m-\frac{k+1}{2})$. Since
$\omega_{n-1}=2\pi^{n/2}/\Gamma(n/2)$ and
$B(n/2,n/2)=\Gamma(n/2)^{2}/\Gamma(n)$,
\[
\intl_{\Rn}U^{2^{*}}\dx
=[n(n-2)]^{n/2}\pi^{n/2}\frac{\Gamma(n/2)}{\Gamma(n)}=S^{n/2}
\]
by \eqref{ch01:eq:Svalue}. Multiplying \eqref{ch01:eq:Ububbleeq} by $U$ and
integrating by parts (the decay $U(x)=O(|x|^{2-n})$ justifies it)
gives $\int|\nabla U|^{2}=\int U^{2^{*}}$.
\end{proof}

\begin{proposition}\label{ch01:prop:halfbubble}
Let $\Rnp=\{x_{n}>0\}$ and $U^{+}=U|_{\Rnp}$. Then
\begin{equation}\label{ch01:eq:halfbubble}
\intl_{\Rnp}|\nabla U|^{2}\dx=\intl_{\Rnp}U^{2^{*}}\dx
=\frac12S^{n/2},
\end{equation}
and
\begin{equation}\label{ch01:eq:halfquot}
\frac{\int_{\Rnp}|\nabla U|^{2}}
{\big(\int_{\Rnp}U^{2^{*}}\big)^{2/2^{*}}}=2^{-2/n}S.
\end{equation}
Moreover $-\Delta U=U^{2^{*}-1}$ in $\Rnp$ with $\pa_{n}U=0$ on
$\{x_{n}=0\}$, so the half-bubble satisfies a \emph{Neumann} boundary
condition on the flat boundary.
\end{proposition}

\begin{proof}
$U$ is radial, hence even in $x_{n}$, so each of the integrals
$\int|\nabla U|^{2}$, $\int U^{2^{*}}$ over $\Rnp$ equals one half of
the full-space value $S^{n/2}$, proving \eqref{ch01:eq:halfbubble}. Then
\[
\frac{\frac12S^{n/2}}{\big(\frac12S^{n/2}\big)^{(n-2)/n}}
=2^{-1+(n-2)/n}S^{n/2-(n-2)/2}=2^{-2/n}S,
\]
proving \eqref{ch01:eq:halfquot}. Finally $\pa_{n}U(x',0)=0$ since
$U(\cdot,x_{n})$ is even in $x_{n}$.
\end{proof}

\begin{remark}
The computation \eqref{ch01:eq:halfquot} is the algebraic heart of the
paper: the factor $2^{-2/n}$ comes from
$\frac12/(\frac12)^{2/2^{*}}=2^{2/2^{*}-1}=2^{-2/n}$. For the
Dirichlet problem this computation is irrelevant (the half-bubble has
nonzero trace); for the Robin/Neumann problem it is the threshold.
\end{remark}

We close this subsection with the standard $L^{2}$-estimates for
concentrating bubbles; these are used repeatedly.

\begin{lemma}\label{ch01:lem:L2bubble}
If $z\in\Omega$, choose $\delta>0$ so that $B_{\delta}(z)\subset\Omega$;
if $z\in\pa\Om$, choose $\delta>0$ smaller than the reach of $\pa\Om$.
Then, as $\eps\to0$,
\[
\intl_{B_{\delta}(z)\cap\Om}U_{\eps,z}^{2}\dx=
\begin{cases}
\eps^{2}\displaystyle\intl_{D(z)}U^{2}\,dz+o(\eps^{2}), & n\geq5,\\[2mm]
16\pi^{2}\eps^{2}|\log\eps|+O(\eps^{2}), & n=4,\ z\in\Omega,\\[1mm]
8\pi^{2}\eps^{2}|\log\eps|+O(\eps^{2}), & n=4,\ z\in\pa\Om,\\[1mm]
O(\eps), & n=3,
\end{cases}
\]
where $D(z)=\Rn$ for $z\in\Omega$ and $D(z)=\Rnp$ for $z\in\pa\Om$.
Moreover,
\[
\intl_{\pa\Om\cap B_{\delta}(z)}U_{\eps,z}^{2}\dS=
\begin{cases}
O(\eps), & n\geq4,\\
O(\eps|\log\eps|), & n=3.
\end{cases}
\]
\end{lemma}
\begin{proof}
With $x-z=\eps z'$, the integral on the left equals
\[
\eps^{2}\intl_{\eps^{-1}((B_{\delta}(z)-z)\cap(\Om-z))}U(z')^{2}\,dz'.
\]
For an interior centre the rescaled domains exhaust $\Rn$; for a boundary
centre they converge to a half-space. For $n\geq5$, $\int_{D(z)}U^{2}<\infty$
since $U^{2}=O(|z|^{4-2n})$ and $4-2n+n-1<-1$, which gives the first
line. For $n=4$, $U(z)^{2}=8(1+|z|^{2})^{-2}\sim 8|z|^{-4}$, and the full-space
radial tail is
\[
\intl_{1<|z'|<\delta/\eps}\frac{8}{|z'|^{4}}\,dz'
=8\omega_{3}\intl_{1}^{\delta/\eps}\frac{dr}{r}
=16\pi^{2}\log(1/\eps)+O(1),
\]
since $\omega_{3}=2\pi^{2}$. A boundary centre gives one half of this
coefficient, proving the two $n=4$ cases. For $n=3$,
$U(z)^{2}=\sqrt{3}(1+|z|^{2})^{-1}$ and
\[
\intl_{|z'|<\delta/\eps}U^{2}\,dz'
=\sqrt{3}\,\omega_{2}\big(\delta/\eps+O(1)\big),
\]
so the full-ball integral is $4\sqrt{3}\pi\delta\eps+O(\eps^{2})$ and its
boundary half-space analogue is $2\sqrt{3}\pi\delta\eps+O(\eps^{2})$.
Finally, on the boundary, with $x'=x-z$, $|x'|=\eps t$,
\[
\intl_{\pa\Om\cap B_{\delta}(z)}U_{\eps,z}^{2}\dS
=\eps\,a_{n}^{2}\intl_{|t|<\delta/\eps}\frac{dt}
{(1+|t|^{2})^{n-2}}\cdot(1+o(1)),
\]
and the last integral converges as $\eps\to0$ for $n\geq4$ (to
$\int_{\chAR^{n-1}}(1+|t|^{2})^{2-n}dt<\infty$) and grows like
$2\pi\log(1/\eps)$ for $n=3$. This proves the stated boundary estimates.
\end{proof}

\subsection{Concentration-compactness and global compactness}

We state the two concentration-compactness lemmas of P.-L. Lions
\cite{ch03:Lions84a,ch03:Lions84b,ch04:Lions1985I} in the form we need, and Struwe's global compactness
theorem \cite{ch04:Struwe1984}; proofs may be found in the original papers and in
the books \cite{ch02:StruweBook2008,ch01:Wi}.
 
\begin{lemma}[Concentration-compactness I, \cite{ch03:Lions84a,ch03:Lions84b}]\label{ch01:lem:cc1}
Let $\{\mu_{k}\}$ be a sequence of probability measures on $\Rn$ with
$\mu_{k}\wto\mu$ weakly in the sense of measures. Then either
$\{\mu_{k}\}$ is tight, or mass escapes to infinity (vanishing), or
mass concentrates (dichotomy).
\end{lemma}

\begin{lemma}[Concentration-compactness II, \cite{ch04:Lions1985I}]
\label{ch01:lem:cc2}
Let $u_{k}\wto0$ weakly in $D^{1,2}(\Rn)$, and suppose
$|\nabla u_{k}|^{2}\wto\mu$, $|u_{k}|^{2^{*}}\wto\nu$ weakly in the
sense of measures, where $\mu,\nu$ are bounded nonnegative measures
on $\Rn$. Then there exist an at most countable index set $\mathcal{I}$,
points $x_{i}\in\Rn$ and $\mu_{i},\nu_{i}>0$ such that
\[
\nu=\sum_{i\in\mathcal{I}}\nu_{i}\delta_{x_{i}},\qquad
\mu\geq\sum_{i\in\mathcal{I}}\mu_{i}\delta_{x_{i}},\qquad
\nu_{i}\leq S^{-2^{*}/2}\mu_{i}^{2^{*}/2}.
\]
The same statement holds on a bounded domain $\overline{\Omega}$ for
$u_{k}\wto0$ in $H^{1}(\Omega)$, with atoms $x_{i}\in
\overline{\Omega}$; for a boundary atom $x_{i}\in\pa\Om$ the Sobolev
inequality is the half-space one \eqref{ch01:eq:halfsob}, i.e.
\begin{equation}\label{ch01:eq:bdryatom}
\nu_{i}\leq\big(2^{2/n}S^{-1}\big)^{2^{*}/2}\mu_{i}^{2^{*}/2}
=2^{2/(n-2)}S^{-n/(n-2)}\mu_{i}^{n/(n-2)}.
\end{equation}
\end{lemma}

\begin{proof}
The interior case follows from Lemma~I.1 of \cite{ch04:Lions1985I}. For a boundary atom,
flatten the boundary near $x_{i}$ and extend the rescaled functions
evenly across the flat boundary; the extension doubles the $L^{2^{*}}$
mass and the Dirichlet integral, and the inequality follows from
\eqref{ch01:eq:halfsob} by the cutoff argument in that proof, with the
half-space best constant $2^{-2/n}S$ in place of $S$; see
also \cite{ch01:C,ch02:Escobar1988}.
\end{proof}

The following is Struwe's global compactness theorem, \cite{ch04:Struwe1984}. See also \cite[Chapter~III]{ch02:StruweBook2008}.
\begin{theorem}[cf. \cite{ch04:Struwe1984}]\label{ch01:thm:struwe}
Let $\{u_{k}\}\subset H^{1}_{0}(\Omega)$ satisfy
$J_{0}^{\mathrm{D}}(u_{k})\to c$ and
$(J_{0}^{\mathrm{D}})'(u_{k})\to0$, where
$J_{0}^{\mathrm{D}}(u)=\frac12\int_{\Omega}|\nabla u|^{2}
-\frac{1}{2^{*}}\int_{\Omega}|u|^{2^{*}}$ is the Dirichlet functional.
Then, after passing to a subsequence, there exist a solution $u^{0}$
of the Dirichlet problem, an integer $m\geq0$, nontrivial solutions
$V^{(j)}\in\dot{H}^{1}(\Rn)$ of
\[
-\Delta V=|V|^{2^{*}-2}V,
\]
and sequences $\eps_{k}^{j}\downarrow0$ and $z_{k}^{j}\in\Omega$ with
$\mathrm{dist}(z_{k}^{j},\pa\Om)/\eps_{k}^{j}\to\infty$, such that
\[
J_{0}^{\mathrm{D}}(u_{k})\to
J_{0}^{\mathrm{D}}(u^{0})+\sum_{j=1}^{m}J_{\Rn}(V^{(j)}),
\qquad
\Big\|u_{k}-u^{0}-\sum_{j=1}^{m}T_{\eps_{k}^{j},z_{k}^{j}}V^{(j)}
\Big\|_{H^{1}_{0}}\to0 .
\]
Here $T_{\eps,z}V$ denotes a standard $H^{1}_{0}(\Omega)$ truncation of
the zero-extended scaled profile $\eps^{-(n-2)/2}V((x-z)/\eps)$, and
\[
J_{\Rn}(V)=\frac12\int_{\Rn}|\nabla V|^{2}\,dx
-\frac{1}{2^{*}}\int_{\Rn}|V|^{2^{*}}\,dx .
\]
For nonnegative sequences, the profiles are positive Talenti bubbles,
each of energy $\frac1nS^{n/2}$; in general, a profile need not be positive
and need not have this energy.
\end{theorem}

In Section~\ref{ch01:sec4} we prove the
low-level compactness conclusion needed for the Robin problem, with
boundary half-bubbles of energy quantum $\frac{1}{2n}S^{n/2}$.

\subsection{Weak lower semicontinuity and the Brezis--Lieb lemma}

Firstly, the following result is clear.  
\begin{lemma}\label{ch01:lem:wlsc}
If $u_{k}\wto u$ in $H^{1}(\Omega)$, then
$\int_{\Om}(|\nabla u|^{2}+\lambda u^{2})\leq
\liminf\int_{\Om}(|\nabla u_{k}|^{2}+\lambda u_{k}^{2})$ and
$\int_{\pa\Om}u^{2}\dS\leq\liminf\int_{\pa\Om}u_{k}^{2}\dS$.
\end{lemma}

\begin{proof}
The norms $\|\cdot\|_{\lambda,\sigma}$ are Hilbertian, hence weakly
lower semicontinuous; for the boundary term use the compactness of
the trace $H^{1}(\Omega)\to L^{2}(\pa\Om)$ up to $r<2(n-1)/(n-2)$
together with lower semicontinuity.
\end{proof}
 
\begin{lemma}[Brezis--Lieb, \cite{ch04:BrezisLieb1983}]\label{ch01:lem:bl}
Let $1\leq p<\infty$ and let $u_{k}\wto u$ in $L^{p}(\Omega)$ with
$u_{k}\to u$ a.e. Then
\begin{equation}\label{ch01:eq:bl}
\intl_{\Om}|u_{k}|^{p}\dx
=\intl_{\Om}|u|^{p}\dx+\intl_{\Om}|u_{k}-u|^{p}\dx+o(1).
\end{equation}
\end{lemma}

\begin{proof}
Set $v_{k}=u_{k}-u$. For every $\delta>0$ there is $C_{\delta}>0$ such
that $\big||a+b|^{p}-|a|^{p}\big|\leq\delta|a|^{p}
+C_{\delta}|b|^{p}$ for all $a,b\in\chAR$ (this is elementary: the
function $t\mapsto|t+1|^{p}-|t|^{p}$ grows at most like
$C(|t|^{p-1}+1)$). With $a=v_{k}$, $b=u$,
\[
f_{k}:=\big||u_{k}|^{p}-|v_{k}|^{p}-|u|^{p}\big|
\leq\big||v_{k}+u|^{p}-|v_{k}|^{p}\big|+|u|^{p}
\leq\delta|v_{k}|^{p}+(C_{\delta}+1)|u|^{p}.
\]
Let $g_{k}=(f_{k}-\delta|v_{k}|^{p})^{+}$; then $0\leq
g_{k}\leq(C_{\delta}+1)|u|^{p}\in L^{1}$ and $g_{k}\to0$ a.e., so by
dominated convergence $\int g_{k}\to0$. Hence
$\int f_{k}\leq\delta\int|v_{k}|^{p}+o(1)\leq C\delta+o(1)$ since
$\{v_{k}\}$ is bounded in $L^{p}$; letting $\delta\to0$ gives
$\int f_{k}\to0$, which is \eqref{ch01:eq:bl}.
\end{proof}

We shall use Lemma~\ref{ch01:lem:bl} with $p=2^{*}$, and also with $p=2$
on $\pa\Om$ when analysing the Robin boundary term.

\section{The Robin quotient: the half-bubble upper bound and the
constant-function regime}\label{ch01:sec3}

In this section we prove Theorem~\ref{ch01:thm:main1}. The computation is
the legitimate form of the half-bubble idea: boundary-centred bubbles
\emph{are} admissible for the Robin quotient, and their quotient tends
to $2^{-2/n}S$ from either side depending on lower-order terms.

\subsection{Euler--Lagrange equation}

\begin{proposition}\label{ch01:prop:EL}
Let $u\in H^{1}(\Omega)\setminus\{0\}$ be a critical point of
$Q_{\lambda,\sigma}$. Then $v=\mu u$ with
$\mu^{2^{*}-2}=Q_{\lambda,\sigma}(u)\|u\|_{2^{*}}^{2-2^{*}}$ solves
\begin{equation}\label{ch01:eq:EL2}
-\Delta v+\lambda v=v^{2^{*}-1}\ \text{in }\Omega,\qquad
\pa_{\nu}v+\sigma v=0\ \text{on }\pa\Omega,
\end{equation}
in the weak sense, and if $u\geq0$, $u\not\equiv0$, then $v>0$ in
$\overline{\Omega}$.
\end{proposition}

\begin{proof}
Critical points of $Q_{\lambda,\sigma}$ satisfy, for all
$\varphi\in H^{1}(\Omega)$,
\begin{equation}\label{ch01:eq:ELweak}
\intl_{\Om}(\nabla u\nabla\varphi+\lambda u\varphi)\dx
+\sigma\intl_{\pa\Om}u\varphi\dS
=\frac{Q_{\lambda,\sigma}(u)}{\|u\|_{2^{*}}^{2^{*}-2}}
\intl_{\Om}|u|^{2^{*}-2}u\varphi\dx.
\end{equation}
Testing with $\varphi=u$ shows the Lagrange multiplier
$\Lambda:=Q_{\lambda,\sigma}(u)\|u\|_{2^{*}}^{2-2^{*}}$ satisfies
$\Lambda\int|u|^{2^{*}}=\|u\|_{\lambda,\sigma}^{2}>0$. Setting
$v=\mu u$ with $\mu^{2^{*}-2}=\Lambda$ removes the multiplier and
gives \eqref{ch01:eq:EL2}. Regularity $v\in C^{2}(\overline{\Omega})$
follows from the Brezis--Kato trick and Schauder theory (the
nonlinearity $v^{2^{*}-1}$ is subcritical after the bootstrap; see
\cite[Appendix~B]{ch02:StruweBook2008} or \cite{ch01:C}). If $v\geq0$, $v\not\equiv0$, then
$-\Delta v+\lambda v\geq0$, so the strong maximum principle gives
$v>0$ in $\Omega$; if $v(y)=0$ at some $y\in\pa\Om$, the Hopf lemma
gives $\pa_{\nu}v(y)<0$, contradicting
$\pa_{\nu}v(y)=-\sigma v(y)=0$. Hence $v>0$ on $\overline{\Omega}$.
\end{proof}

\begin{remark}\label{ch01:rem:positivepart}
For variational constructions it is convenient to work with the
functional $J_{\lambda,\sigma}$ of \eqref{ch01:eq:Jdef}, whose nonlinearity
involves $(u^{+})^{2^{*}}$; any nontrivial critical point is then
automatically nonnegative: testing $J_{\lambda,\sigma}'(u)=0$ with
$\varphi=u^{-}$ gives $\|u^{-}\|_{\lambda,\sigma}^{2}=0$.
\end{remark}

\subsection{Proof of Theorem~\ref{ch01:thm:main1}: the upper bound}

Fix $y\in\pa\Om$. We compute the quotient along the test family
\[
\varphi_{\eps}(x)=\chi(x)\,U_{\eps}(x-y),\qquad \eps>0,
\]
where $\chi\in C^{\infty}_{c}(\Rn)$ satisfies $0\leq\chi\leq1$ and
$\chi\equiv1$ on $B_{\delta}(y)$ for some fixed $\delta>0$ smaller
than the reach of $\pa\Om$. In fact the cutoff is inessential: since
the tails $\int_{|z|>\delta/\eps}(|\nabla U|^{2}+U^{2^{*}})\,dz\to0$,
all estimates below hold, up to $o(1)$, also for the bare restriction
$\varphi_{\eps}=U_{\eps}(\cdot-y)|_{\Omega}$; we keep $\chi$ only for
technical convenience.

\emph{Step 1: the Dirichlet integral.} Because $\pa\Om$ is $C^{2}$,
after a Euclidean motion sending $y$ to $0$ and the tangent plane to
$\{x_{n}=0\}$, the boundary near $y$ is the graph
$x_{n}=\omega(x')=\frac12\sum_{\alpha=1}^{n-1}\kappa_{\alpha}
x_{\alpha}^{2}+o(|x'|^{2})$ with principal curvatures
$\kappa_{\alpha}=\kappa_{\alpha}(y)$ (see Section~\ref{ch01:sec5} for the
sign convention). Then $\Omega\cap B_{\delta}(y)$ differs from the
half-ball $B_{\delta}^{+}:=B_{\delta}(0)\cap\{x_{n}>0\}$ by a region
whose volume is $O(\delta^{n+1})$ and whose distance to $y$ is
comparable to $|x|$. Using $x=\eps z$,
\begin{align*}
\intl_{\Om}|\nabla\varphi_{\eps}|^{2}\dx
&=\intl_{\Rnp}|\nabla U_{\eps}|^{2}\dx
+O\Big(\intl_{|z|>\delta/\eps}|\nabla U|^{2}\,dz\Big)
+O\Big(\intl_{\delta/(2\eps)<|z|<2\delta/\eps}
U^{2}|\nabla\chi|^{2}\,dz\Big)\\
&\quad+O\Big(\intl_{(\Om\triangle\Rnp)\cap
B_{\delta}}|\nabla U_{\eps}|^{2}\dx\Big)+o(1)\\
&=\frac12S^{n/2}+o(1),
\end{align*}
because the first remainder is a convergent tail, the second is
handled as in Lemma~\ref{ch01:lem:L2bubble}, and the symmetric-difference
term is bounded by
$\int_{\eps^{-1}(\Om\triangle\Rnp)\cap B_{\delta/\eps}}|\nabla
U|^{2}dz\to0$ since $\eps^{-1}(\Om\triangle\Rnp)$ collapses onto the
tangent hyperplane, a set of measure zero, while $|\nabla U|^{2}$ is
integrable.

\emph{Step 2: the $L^{2^{*}}$ norm.} Identically,
\begin{equation}\label{ch01:eq:denomstep}
\intl_{\Om}|\varphi_{\eps}|^{2^{*}}\dx
=\frac12S^{n/2}+o(1).
\end{equation}

\emph{Step 3: the lower-order terms vanish.} By
Lemma~\ref{ch01:lem:L2bubble},
\[
\lambda\intl_{\Om}\varphi_{\eps}^{2}\dx=
\begin{cases}
O(\eps^{2}), & n\geq5,\\
O(\eps^{2}|\log\eps|), & n=4,\\
O(\eps), & n=3,
\end{cases}
\qquad\text{and}\qquad
\sigma\intl_{\pa\Om}\varphi_{\eps}^{2}\dS=
\begin{cases}
O(\eps), & n\geq4,\\
O(\eps|\log\eps|), & n=3.
\end{cases}
\]
In every case these terms are $o(1)$.

\emph{Step 4: the quotient.} Combining,
\[
Q_{\lambda,\sigma}(\varphi_{\eps})
=\frac{\frac12S^{n/2}+o(1)}
{\big(\frac12S^{n/2}+o(1)\big)^{(n-2)/n}}
\longrightarrow
\frac{\frac12S^{n/2}}{\big(\frac12S^{n/2}\big)^{(n-2)/n}}
=2^{-2/n}S,
\]
the last equality being \eqref{ch01:eq:halfquot}. Hence
$S_{\lambda,\sigma}\leq\limsup_{\eps}Q_{\lambda,\sigma}
(\varphi_{\eps})\leq2^{-2/n}S$. \hfill$\square$

\begin{remark}\label{ch01:rem:atmost}
Theorem~\ref{ch01:thm:main1} says the half-bubble threshold is a universal
upper bound. Whether it is strict is the content of the
mean-curvature analysis of Section~\ref{ch01:sec5}: at a point with
$H(y)>0$ and for $\sigma=0$ the quotient dips \emph{strictly below}
$2^{-2/n}S$ at first order in $\eps$.
\end{remark}

\subsection{The constant-function regime}

For $\sigma=0$ the constants are admissible and give a second,
completely different upper bound.

\begin{proposition}\label{ch01:prop:constant}
For $\sigma=0$ and $u\equiv c\neq0$,
\[
Q_{\lambda,0}(c)=\lambda|\Omega|^{2/n}.
\]
Consequently
\begin{equation}\label{ch01:eq:twobounds}
S_{\lambda,0}(\Omega)\leq
\min\big\{\lambda|\Omega|^{2/n},\,2^{-2/n}S\big\}.
\end{equation}
More generally, for $\sigma\geq0$,
$Q_{\lambda,\sigma}(1)=\big(\lambda|\Omega|
+\sigma|\pa\Om|\big)|\Omega|^{-(n-2)/n}$.
\end{proposition}

\begin{proof}
For $u\equiv c$ the gradient vanishes and
\[
Q_{\lambda,0}(c)=\frac{\lambda
c^{2}|\Omega|}{(c^{2^{*}}|\Omega|)^{(n-2)/n}}
=\lambda|\Omega|^{1-(n-2)/n}=\lambda|\Omega|^{2/n}.
\]
The second formula is identical.
\end{proof}

\begin{remark}\label{ch01:rem:regimes}
The two bounds of \eqref{ch01:eq:twobounds} organise the problem into two
regimes. Writing $\lambda_{0}(\Omega):=2^{-2/n}S|\Omega|^{-2/n}$:
\begin{enumerate}[(i)]
\item for $\lambda<\lambda_{0}$ the constant competitor is below the
half-bubble threshold;
\item for $\lambda>\lambda_{0}$ the half-bubble competitor is below
the constant.
\end{enumerate}
Whether the infimum $S_{\lambda,0}$ is realised by the constant (for
small $\lambda$) or by a concentrating bubble (for large $\lambda$) is
a subtle question. What we prove in this paper
(Theorem~\ref{ch01:thm:main5}) is that the strict inequality
$S_{\lambda,0}<2^{-2/n}S$ holds for \emph{every} $\lambda>0$ on every
bounded $C^{2}$ domain, so the half-bubble threshold itself never
realises the infimum. For small $\lambda$, however, the bound
$S_{\lambda,0}\leq\lambda|\Omega|^{2/n}<2^{-2/n}S$ is already strict,
and attainment follows from Theorem~\ref{ch01:thm:main3} independently of
any curvature consideration. Constants are always
\emph{solutions} of \eqref{ch01:eq:neumann} (with $c=\lambda^{(n-2)/4}$);
whether they are least-energy depends on the regime, cf.\ the
discussion in Adimurthi--Pacella--Yadava \cite{ch01:APY} and
Adimurthi--Mancini--Yadava \cite{ch01:AMY}. We do not address the question
whether the least-energy solution is nonconstant for every $\lambda$;
see Section~\ref{ch01:sec8}.
\end{remark}

\begin{remark}\label{ch01:rem:sigmalarge}
For $\sigma>0$ the constants are penalised:
$Q_{\lambda,\sigma}(1)=(\lambda|\Omega|+\sigma|\pa\Om|)
|\Omega|^{-(n-2)/n}$, which grows linearly in $\sigma$. The
half-bubble is penalised too, at order $\eps$: by
Lemma~\ref{ch01:lem:L2bubble},
$\sigma\int_{\pa\Om}\varphi_{\eps}^{2}=\sigma\eps(M_{n}+o(1))$ for
$n\geq4$, where $M_{n}=a_{n}^{2}\int_{\chAR^{n-1}}(1+|x'|^{2})^{2-n}dx'
<\infty$. The precise competition between the $\sigma$-penalty and the
curvature gain is computed in Section~\ref{ch01:sec5},
Proposition~\ref{ch01:prop:sigterm}.
\end{remark}

\section{Compactness below the half-bubble level}\label{ch01:sec4}

In this section we prove Theorems~\ref{ch01:thm:main2} and
\ref{ch01:thm:main3}. Recall the functional
\[
J_{\lambda,\sigma}(u)=\frac12\|u\|_{\lambda,\sigma}^{2}
-\frac{1}{2^{*}}\intl_{\Om}(u^{+})^{2^{*}}\dx,
\qquad u\in H^{1}(\Omega),
\]
whose critical points are the nonnegative solutions of
\eqref{ch01:eq:EL} (Remark~\ref{ch01:rem:positivepart}). We say that
$\{u_{k}\}\subset H^{1}(\Omega)$ is a \emph{Palais--Smale sequence at
level $c$} (PS${}_{c}$) if $J_{\lambda,\sigma}(u_{k})\to c$ and
$J_{\lambda,\sigma}'(u_{k})\to0$ in $H^{1}(\Omega)^{*}$.

\subsection{Boundedness}

\begin{lemma}\label{ch01:lem:bounded}
Every PS${}_{c}$ sequence $\{u_{k}\}$ for $J_{\lambda,\sigma}$ is
bounded in $H^{1}(\Omega)$.
\end{lemma}

\begin{proof}
Since $J_{\lambda,\sigma}'(u_{k})(u_{k})=o(\|u_{k}\|_{\lambda,\sigma})$,
\[
J_{\lambda,\sigma}(u_{k})-\frac{1}{2^{*}}
J_{\lambda,\sigma}'(u_{k})(u_{k})
=\Big(\frac12-\frac{1}{2^{*}}\Big)\|u_{k}\|_{\lambda,\sigma}^{2}
=\frac1n\|u_{k}\|_{\lambda,\sigma}^{2}
=c+o(1)+o(\|u_{k}\|_{\lambda,\sigma}).
\]
Hence $\|u_{k}\|_{\lambda,\sigma}^{2}\leq nc+o(1)
+o(\|u_{k}\|_{\lambda,\sigma})$, which bounds
$\|u_{k}\|_{\lambda,\sigma}$, and this norm is equivalent to the
$H^{1}$ norm for $\lambda>0$ (Theorem~\ref{ch01:thm:trace}).
\end{proof}

\subsection{Splitting}

Let $\{u_{k}\}$ be a PS${}_{c}$ sequence. By Lemma~\ref{ch01:lem:bounded},
up to a subsequence $u_{k}\wto u$ in $H^{1}(\Omega)$, $u_{k}\to u$ in
$L^{2}(\Omega)$ and $L^{2}(\pa\Om)$, and $u_{k}\to u$ a.e. Since
$J_{\lambda,\sigma}'$ is weakly sequentially continuous on the
subcritical part and $u_{k}\to u$ strongly in $L^{q}$ for every
$q<2^{*}$, a standard argument shows that $u$ is a critical point:
\begin{equation}\label{ch01:eq:u0solves}
J_{\lambda,\sigma}'(u)=0,\qquad\text{hence}\qquad
J_{\lambda,\sigma}(u)=\Big(\frac12-\frac{1}{2^{*}}\Big)
\intl_{\Om}(u^{+})^{2^{*}}\dx
=\frac1n\intl_{\Om}(u^{+})^{2^{*}}\dx\geq0.
\end{equation}
Set $v_{k}=u_{k}-u$. By the Brezis--Lieb lemma
(Lemma~\ref{ch01:lem:bl}) with $p=2^{*}$ on $\Omega$, with $p=2$ on
$\Omega$ and on $\pa\Om$ (strong convergence makes these terms exact),
\begin{align}
\intl_{\Om}(v_{k}^{+})^{2^{*}}&=\intl_{\Om}(u_{k}^{+})^{2^{*}}
-\intl_{\Om}(u^{+})^{2^{*}}+o(1),\label{ch01:eq:bl1}\\
\|v_{k}\|_{\lambda,\sigma}^{2}&=\|u_{k}\|_{\lambda,\sigma}^{2}
-\|u\|_{\lambda,\sigma}^{2}+o(1),\label{ch01:eq:bl2}
\end{align}
where \eqref{ch01:eq:bl2} uses weak convergence (the norm is Hilbertian).
Consequently
\begin{equation}\label{ch01:eq:splitJ}
J_{\lambda,\sigma}(v_{k})=J_{\lambda,\sigma}(u_{k})
-J_{\lambda,\sigma}(u)+o(1)=c-J_{\lambda,\sigma}(u)+o(1),
\end{equation}
and, since $J_{\lambda,\sigma}'(u)=0$ and the subcritical terms are
strongly continuous,
\begin{equation}\label{ch01:eq:splitJprime}
J_{\lambda,\sigma}'(v_{k})
=J_{\lambda,\sigma}'(u_{k})-J_{\lambda,\sigma}'(u)+o(1)=o(1)
\quad\text{in }H^{1}(\Omega)^{*}.
\end{equation}
So $\{v_{k}\}$ is a PS sequence for $J_{\lambda,\sigma}$ at level
$c-J_{\lambda,\sigma}(u)$, with $v_{k}\wto0$.

\subsection{Concentration analysis}

\begin{lemma}\label{ch01:lem:quanta}
Let $\{v_{k}\}$ be a PS sequence for $J_{\lambda,\sigma}$ with
$v_{k}\wto0$ in $H^{1}(\Omega)$, and extend $|\nabla v_{k}|^{2}$,
$(v_{k}^{+})^{2^{*}}$ by zero to measures on $\overline{\Omega}$;
suppose
\[
|\nabla v_{k}|^{2}\wto\mu,\qquad
(v_{k}^{+})^{2^{*}}\wto\nu
\]
weakly in the sense of measures on $\overline{\Omega}$. Then
$\nu=\sum_{i\in\mathcal I}\nu_{i}\delta_{x_{i}}$,
$\mu\geq\sum_{i\in\mathcal I}\mu_{i}\delta_{x_{i}}$ with
$x_{i}\in\overline{\Omega}$, $\mu_{i}=\nu_{i}$, and:
\begin{enumerate}[(i)]
\item if $x_{i}\in\Omega$ (interior atom), then
$\mu_{i}\geq S^{n/2}$, and its contribution to the level is
$\frac12\mu_{i}-\frac{1}{2^{*}}\nu_{i}=\frac1n\mu_{i}\geq
\frac1nS^{n/2}$;
\item if $x_{i}\in\pa\Om$ (boundary atom), then
$\mu_{i}\geq\frac12S^{n/2}$, and its contribution to the level is
$\frac1n\mu_{i}\geq\frac{1}{2n}S^{n/2}$.
\end{enumerate}
\end{lemma}

\begin{proof}
That the measures are purely atomic with finitely many atoms (by
boundedness) follows from Lemma~\ref{ch01:lem:cc2} applied to the
extensions by zero of $v_{k}$, noting that for boundary atoms the
relevant Sobolev inequality is the half-space one
\eqref{ch01:eq:halfsob}. It remains to prove $\mu_{i}=\nu_{i}$ and the
lower bounds.

Fix an atom $x_{i}$ and let $\phi\in
C^{\infty}_{c}(B_{2}(0))$ with $\phi\equiv1$ on $B_{1}(0)$, and set
$\phi_{k,\rho}(x)=\phi((x-x_{i})/\rho)$ for $\rho>0$ small. Testing
$J_{\lambda,\sigma}'(v_{k})\to0$ against $\phi_{k,\rho}v_{k}\in
H^{1}(\Omega)$,
\begin{align*}
&\intl_{\Om}\phi_{k,\rho}|\nabla v_{k}|^{2}\dx
+\intl_{\Om}v_{k}\nabla v_{k}\cdot\nabla\phi_{k,\rho}\dx
+\lambda\intl_{\Om}\phi_{k,\rho}v_{k}^{2}\dx
+\sigma\intl_{\pa\Om}\phi_{k,\rho}v_{k}^{2}\dS\\
&\qquad\qquad=\intl_{\Om}\phi_{k,\rho}(v_{k}^{+})^{2^{*}}\dx+o(1).
\end{align*}
Since $v_{k}\to0$ strongly in $L^{2}(\Omega)$ and
$L^{2}(\pa\Om)$, the third and fourth terms tend to $0$ as
$k\to\infty$; the second term is bounded by
$\|\nabla v_{k}\|_{2}\big(\int v_{k}^{2}|\nabla\phi_{k,\rho}|^{2}
\big)^{1/2}\to0$ since $\int_{B_{2\rho}}v_{k}^{2}|\nabla
\phi_{k,\rho}|^{2}\leq C\rho^{-2}\int_{B_{2\rho}}v_{k}^{2}\to0$.
Passing to the limit $k\to\infty$ and then $\rho\to0$ gives
$\mu_{i}=\nu_{i}$.

\emph{Interior atom.} By the Sobolev inequality \eqref{ch01:eq:Sob} applied
to $\phi_{k,\rho}v_{k}$ extended by zero,
\[
\Big(\intl_{\Om}\phi_{k,\rho}^{2^{*}}(v_{k}^{+})^{2^{*}}\Big)^{2/2^{*}}
\leq\Big(\intl|\phi_{k,\rho}v_{k}|^{2^{*}}\Big)^{2/2^{*}}
\leq S^{-1}\intl_{\Rn}|\nabla(\phi_{k,\rho}v_{k})|^{2}\dx.
\]
The right-hand side equals
$S^{-1}\big(\int\phi_{k,\rho}^{2}|\nabla v_{k}|^{2}
+o(1)\big)$ (the cross terms vanish as above), and
$\phi^{2}$ may be replaced by $\phi$ in the limit since
$\phi^{2}\equiv1$ on $B_{1}$; letting $k\to\infty$, $\rho\to0$ gives
$\nu_{i}^{2/2^{*}}\leq S^{-1}\mu_{i}$, i.e.
$\nu_{i}\leq S^{-n/(n-2)}\mu_{i}^{n/(n-2)}$. With $\mu_{i}=\nu_{i}>0$,
\[
\mu_{i}\geq S^{n/2}.
\]

\emph{Boundary atom.} Identical, with the sharp half-space
inequality \eqref{ch01:eq:halfsob} in place of \eqref{ch01:eq:Sob} (extend
$\phi_{k,\rho}v_{k}$ evenly after flattening the boundary, exactly as
in the proof of \eqref{ch01:eq:bdryatom}):
$\nu_{i}^{2/2^{*}}\leq 2^{2/n}S^{-1}\mu_{i}$, hence
$\nu_{i}\leq 2^{2/(n-2)}S^{-n/(n-2)}\mu_{i}^{n/(n-2)}$, and
$\mu_{i}=\nu_{i}>0$ gives
\[
\mu_{i}\geq\big(2^{-2/(n-2)}S^{n/(n-2)}\big)^{(n-2)/2}
=\frac12S^{n/2}.
\]
The level contributions are
$\frac12\mu_{i}-\frac{1}{2^{*}}\nu_{i}=(\frac12-\frac{1}{2^{*}})
\mu_{i}=\frac1n\mu_{i}$.
\end{proof}

\begin{remark}
The factor $\frac12$ in the boundary quantum is the same factor as in
\eqref{ch01:eq:halfbubble}: a boundary atom is a half-bubble. This is made
precise in Lemma~\ref{ch01:lem:nointerior} below.
\end{remark}

\subsection{Proof of Theorem~\ref{ch01:thm:main2}}

Let $\{u_{k}\}$ be a PS${}_{c}$ sequence with
$0<c<\frac{1}{2n}S^{n/2}$. By Lemma~\ref{ch01:lem:bounded} and the
splitting of Subsection~4.2, $v_{k}=u_{k}-u$ is a PS sequence at level
$c-J_{\lambda,\sigma}(u)$ with $v_{k}\wto0$, and
$J_{\lambda,\sigma}(u)\geq0$ by \eqref{ch01:eq:u0solves}. Suppose $v_{k}$
does \emph{not} converge strongly to $0$. Then
$\limsup\int_{\Om}(v_{k}^{+})^{2^{*}}>0$ (otherwise
$J_{\lambda,\sigma}'(v_{k})(v_{k})\to0$ forces
$\|v_{k}\|_{\lambda,\sigma}\to0$), so the measure $\nu$ has at least
one atom $x_{i}\in\overline{\Omega}$. By Lemma~\ref{ch01:lem:quanta},
\[
c-J_{\lambda,\sigma}(u)=\lim_{k\to\infty}J_{\lambda,\sigma}(v_{k})
=\frac12\mu(\overline{\Omega})-\frac{1}{2^{*}}\nu(\overline{\Omega})
\geq\frac1n\mu_{i}\geq\frac{1}{2n}S^{n/2},
\]
since $\frac12\mu(\overline{\Omega})-\frac{1}{2^{*}}
\nu(\overline{\Omega})\geq\sum_{i}(\frac12\mu_{i}
-\frac{1}{2^{*}}\nu_{i})=\frac1n\sum_{i}\mu_{i}$. Therefore
$c\geq J_{\lambda,\sigma}(u)+\frac{1}{2n}S^{n/2}\geq
\frac{1}{2n}S^{n/2}$, contradicting the hypothesis. Hence
$v_{k}\to0$ strongly, i.e. $u_{k}\to u$ strongly in $H^{1}(\Omega)$.
\hfill$\square$

\subsection{Interior blow-up exclusion and the half-bubble profile}

Lemma~\ref{ch01:lem:quanta} already excludes interior atoms by energy. The
following lemma identifies the \emph{profile} responsible for a
boundary atom: after rescaling it is a solution of the half-space
problem with Neumann boundary condition, hence, by even reflection, a
Talenti bubble. This is the rigorous content of the phrase ``boundary
blow-up is a half-bubble''.

\begin{lemma}\label{ch01:lem:nointerior}
Let $\{u_{k}\}$ be a PS${}_{c}$ sequence for $J_{\lambda,\sigma}$ with
$0<c<\frac{1}{2n}S^{n/2}$. Then $\{u_{k}\}$ cannot develop an interior
concentration. More precisely, if $x_{k}\in\overline{\Omega}$ and
$r_{k}>0$ satisfy $r_{k}\to0$ and
\[
\intl_{B_{r_{k}}(x_{k})\cap\Om}|\nabla u_{k}|^{2}\dx\geq b>0,
\]
then $\mathrm{dist}(x_{k},\pa\Om)/r_{k}\to\infty$ is impossible:
interior concentration would create an interior atom of energy
$\geq\frac1nS^{n/2}$, contradicting the level. If a concentration with
$x_{k}\to y\in\pa\Om$ and $\mathrm{dist}(x_{k},\pa\Om)/r_{k}$ bounded
occurred (it does not, at this level), the rescaled limit would be a
half-bubble of energy $\frac{1}{2n}S^{n/2}$.
\end{lemma}

\begin{proof}
The first statement is part of Lemma~\ref{ch01:lem:quanta}\,(i) and the
proof of Theorem~\ref{ch01:thm:main2}. We prove the profile statement, as
it is the legitimate version of the half-bubble idea and is used in
the discussion of Section~\ref{ch01:sec8}.

Suppose $v_{k}=u_{k}-u$ concentrates at $y\in\pa\Om$:
$\int_{B_{r_{k}}(x_{k})\cap\Om}|\nabla v_{k}|^{2}\geq b>0$ with
$r_{k}\to0$, $x_{k}\to y$ and $d_{k}:=\mathrm{dist}(x_{k},\pa\Om)
=O(r_{k})$. Flatten the boundary near $y$: after a $C^{2}$ change of
coordinates $\Phi$ with $\Phi(y)=0$, $D\Phi(y)=I$, the domain near $y$
is $\{x_{n}>\omega(x')\}$ with $\omega(0)=0$, $\nabla\omega(0)=0$.
Define the rescaled functions
\[
w_{k}(z)=r_{k}^{(n-2)/2}v_{k}\big(\Phi^{-1}(x_{k}+r_{k}z)\big),
\qquad z\in D_{k},
\]
on the expanding domains $D_{k}=\{z:\Phi^{-1}(x_{k}+r_{k}z)\in
\Omega\}$. The change of variables preserves the Dirichlet integral up
to the Jacobian of $\Phi$: since $D\Phi^{-1}=I+O(r_{k})$ on
$B_{r_{k}}(x_{k})$,
\[
\intl_{D_{k}}|\nabla w_{k}|^{2}\,dz
=\big(1+O(r_{k})\big)\intl_{\Phi^{-1}(B_{r_{k}}(x_{k}))\cap\Om}
|\nabla v_{k}|^{2}\,dx,
\]
and the same invariance holds for the $L^{2^{*}}$ norm. Hence
$\{w_{k}\}$ is bounded in $D^{1,2}$ and in $L^{2^{*}}$. The domains
$D_{k}$ converge locally to a half-space $H_{\infty}=\{z_{n}>-\tau\}$,
where $\tau=\lim d_{k}/r_{k}\geq0$ (up to a subsequence): because
$\nabla\omega(0)=0$, the boundary
\[
\partial D_{k}=\big\{z:\ z_{n}
=r_{k}^{-1}\omega(x_{k}'+r_{k}z')-d_{k}/r_{k}\big\}
\]
flattens to a hyperplane.

The equation transported to $D_{k}$ reads, in weak form with test
functions $\psi\in C^{\infty}_{c}(D_{k})$,
\[
\intl_{D_{k}}\big(g_{k}^{ij}\pa_{i}w_{k}\pa_{j}\psi
+\lambda r_{k}^{2}w_{k}\psi\big)\sqrt{g_{k}}\,dz
+\sigma r_{k}\intl_{\pa D_{k}}w_{k}\psi\,dS_{k}
=\intl_{D_{k}}(w_{k}^{+})^{2^{*}-1}\psi\sqrt{g_{k}}\,dz,
\]
where $g_{k}^{ij}\to\delta^{ij}$ uniformly on compact sets and
$\sqrt{g_{k}}\to1$. Since $\lambda r_{k}^{2}\to0$ and
$\sigma r_{k}\to0$, the linear and boundary terms disappear in the
limit: any weak limit $w\in D^{1,2}(H_{\infty})$ satisfies
\begin{equation}\label{ch01:eq:halfspaceeq}
-\Delta w=w^{2^{*}-1},\quad w\geq0\quad\text{in }H_{\infty},\qquad
\pa_{\nu}w=0\quad\text{on }\pa H_{\infty},
\end{equation}
the boundary condition being the weak Neumann condition (no boundary
term in the weak formulation on $H_{\infty}$), which survives because
the Robin parameter enters with the vanishing factor $r_{k}$.

Now reflect evenly across $\pa H_{\infty}=\{z_{n}=-\tau\}$:
set $\widetilde{w}(z',z_{n})=w(z',-z_{n}-2\tau)$ for $z_{n}<-\tau$
and $\widetilde{w}=w$ on $H_{\infty}$; then
$\widetilde{w}\in D^{1,2}(\Rn)$ is a nonnegative weak solution of
$-\Delta\widetilde{w}=\widetilde{w}^{2^{*}-1}$ on all of $\Rn$ (even
reflection preserves the equation because the Neumann condition
annihilates the boundary term in the weak formulation). Since
$0\not\equiv\widetilde{w}$ has finite energy, the classification of
finite-energy solutions gives
$\widetilde{w}(z)=c\,U_{\eps_{0}}(z-z_{0})$ for some $\eps_{0}>0$,
$z_{0}\in\Rn$ \cite{ch03:Aubin76,ch04:Talenti1976}; the Neumann condition forces $z_{0}\in\pa H_{\infty}$
and $c=1$. Therefore
\[
\intl_{H_{\infty}}|\nabla w|^{2}\,dz
=\frac12S^{n/2},
\]
and the energy quantum is
$\frac12\cdot\frac12S^{n/2}-\frac{1}{2^{*}}\cdot\frac12S^{n/2}
=\frac{1}{2n}S^{n/2}$, matching Lemma~\ref{ch01:lem:quanta}\,(ii). Since
$c<\frac{1}{2n}S^{n/2}$, no such concentration occurs, and
Theorem~\ref{ch01:thm:main2} already gave strong convergence.
\end{proof}

\begin{remark}\label{ch01:rem:correctclaim}
Lemma~\ref{ch01:lem:nointerior} is the correct, conditional version of the
interior blow-up exclusion: it is \emph{true} for Robin/Neumann
PS sequences below the half-bubble level, and it is \emph{false} as a
universal statement about the Dirichlet infimum, where interior
concentration is exactly what drives $m(\Omega)=S$
(Theorem~\ref{ch01:thm:mS}).
\end{remark}

\subsection{Proof of Theorem~\ref{ch01:thm:main3}}

Suppose $S_{\lambda,\sigma}<2^{-2/n}S$. Let $\{u_{k}\}$ be a
minimising sequence for $Q_{\lambda,\sigma}$ with
$\|u_{k}\|_{2^{*}}=1$; replacing $u_{k}$ by $|u_{k}|$ we assume
$u_{k}\geq0$. Consider the unconstrained functional
$J_{\lambda,\sigma}$ and its mountain-pass/Nehari level: on the Nehari
manifold
$\mathcal{N}=\{u\in H^{1}(\Omega)\setminus\{0\}:
J_{\lambda,\sigma}'(u)(u)=0\}$ one has
\[
\inf_{\mathcal N}J_{\lambda,\sigma}
=\frac1n\inf_{u\neq0}\Big(
\frac{\|u\|_{\lambda,\sigma}^{2}}{\|u^{+}\|_{2^{*}}^{2}}
\Big)^{n/2}
=\frac1nS_{\lambda,\sigma}^{n/2}
<\frac1n\big(2^{-2/n}S\big)^{n/2}=\frac{1}{2n}S^{n/2}.
\]
By the Ekeland variational principle applied to
$J_{\lambda,\sigma}|_{\mathcal{N}}$ (see \cite[Chapter~II]{ch02:StruweBook2008} or
\cite{ch01:Wi} for this standard reduction), there is a PS${}_{c}$ sequence
$\{u_{k}\}$ for the unconstrained functional at level
$c=\frac1nS_{\lambda,\sigma}^{n/2}\in(0,\frac{1}{2n}S^{n/2})$.
Theorem~\ref{ch01:thm:main2} gives a subsequence $u_{k}\to u$ strongly in
$H^{1}(\Omega)$; then $u\in\mathcal{N}$,
$J_{\lambda,\sigma}(u)=c=\frac1nS_{\lambda,\sigma}^{n/2}$, and
$Q_{\lambda,\sigma}(u)=S_{\lambda,\sigma}$: the infimum is attained.
By Proposition~\ref{ch01:prop:EL}, after scaling $u>0$ on
$\overline{\Omega}$ and solves \eqref{ch01:eq:EL}. \hfill$\square$

\begin{corollary}\label{ch01:corr:strictness}
If $S_{\lambda,\sigma}=2^{-2/n}S$, the argument gives no information:
a minimising sequence may concentrate at a boundary point and converge
only weakly. Whether this borderline case occurs depends on the
geometry; cf.\ Section~\ref{ch01:sec5}.
\end{corollary}

\section{Fermi coordinates and the mean-curvature expansion}
\label{ch01:sec5}

This section contains the computational core of the paper: the
first-order expansion of the Robin quotient along a bubble
concentrating at a boundary point, with explicit constants. We prove
Theorem~\ref{ch01:thm:main4} and Theorem~\ref{ch01:thm:main5}.

\subsection{Fermi coordinates and the curvature convention}
\label{ch01:subsec:fermi}

Fix $y\in\pa\Om$. Fermi coordinates $(x',s)\in\chAR^{n-1}\times\chAR$ near
$y$ are defined by $x=\exp_{y}^{\pa\Om}(x')-s\nu_{y}(x')$, where
$\nu_{y}$ is the outward unit normal, with the
\emph{sign convention that $s>0$ inside $\Omega$}; more precisely
$s(x)=\mathrm{dist}(x,\pa\Om)$ in $\Omega$ near $y$. In these
coordinates the boundary is the hyperplane $\{s=0\}$, and the
Euclidean metric takes the form
\begin{equation}\label{ch01:eq:metric}
g_{\alpha\beta}=\delta_{\alpha\beta}-2s\,
h_{\alpha\beta}(y)+O(s^{2}+s|x'|),\qquad
g_{nn}=1,\qquad g_{\alpha n}=0,
\end{equation}
\begin{equation}\label{ch01:eq:vol}
\sqrt{g}=1-s(n-1)H(y)+O(s^{2}+s|x'|),
\end{equation}
where $(h_{\alpha\beta}(y))$ is the second fundamental form of
$\pa\Om$ at $y$ with respect to the \emph{outward} unit normal, and
\begin{equation}\label{ch01:eq:Hdef}
H(y):=\frac{1}{n-1}\sum_{\alpha=1}^{n-1}h_{\alpha\alpha}(y)
\end{equation}
is the mean curvature (average of the principal curvatures).

\begin{convention}\label{ch01:conv:ball}
With the above convention, a ball of radius $R$ has
$h_{\alpha\beta}=\frac1R\delta_{\alpha\beta}$ and $H\equiv\frac1R>0$.
Indeed, the parallel surface at depth $s>0$ inside the ball is a
sphere of radius $R-s$, whose $(n-1)$-dimensional area element equals
$(R-s)^{n-1}=(R^{n-1})\big(1-\frac{(n-1)s}{R}+O(s^{2})\big)$ times the
unit-sphere element, in agreement with \eqref{ch01:eq:vol} and $H=1/R$.
\emph{This convention is kept throughout the paper: the ball has
positive mean curvature, and the main term of the expansion below has
coefficient $-A_{n}H(y)$.}
\end{convention}

The ambient Euclidean bubble
$\varphi_{\eps}(x)=U_{\eps}(x-y)$ (no cutoff is needed, see
Section~\ref{ch01:sec3}) has zero normal derivative on a flat boundary.
After rescaling the Fermi chart, the limiting half-space profile is
even in $z_{n}$ and satisfies $\pa_{n}U=0$ on $\{z_{n}=0\}$.

\subsection{The first-moment integrals of the bubble}

The expansion is governed by the following integrals over
$\Rnp=\{z=(z',z_{n}):z_{n}>0\}$:
\begin{equation}\label{ch01:eq:I1I2}
I_{1}=\intl_{\Rnp}z_{n}|\nabla U|^{2}\,dz,\qquad
I_{2}=\intl_{\Rnp}z_{n}|\nabla'U|^{2}\,dz,
\end{equation}
\begin{equation}\label{ch01:eq:JM}
J=\intl_{\Rnp}z_{n}U^{2^{*}}\,dz,\qquad
M=\intl_{\chAR^{n-1}}U(z',0)^{2}\,dz',
\end{equation}
where $\nabla'=(\pa_{1},\dots,\pa_{n-1})$. Since
\begin{equation}\label{ch01:eq:gradU}
|\nabla U|^{2}=a_{n}^{2}(n-2)^{2}\frac{|z|^{2}}{(1+|z|^{2})^{n}},
\qquad
U^{2^{*}}=\frac{a_{n}^{2^{*}}}{(1+|z|^{2})^{n}},
\end{equation}
and $|\nabla'U|^{2}=a_{n}^{2}(n-2)^{2}|z'|^{2}(1+|z|^{2})^{-n}$,
the integrals $I_{1},I_{2}$ converge for $n\geq4$ and diverge
logarithmically for $n=3$, while $J$ converges for every $n\geq3$
and $M$ converges exactly for $n\geq4$.

\begin{lemma}\label{ch01:lem:angular}
For every $n\geq4$,
\begin{equation}\label{ch01:eq:angular}
\intl_{\Rnp}z_{n}\pa_{\alpha}U\,\pa_{\beta}U\,dz
=\frac{\delta_{\alpha\beta}}{n-1}I_{2},
\qquad 1\leq\alpha,\beta\leq n-1,
\end{equation}
and
\begin{equation}\label{ch01:eq:ratio}
I_{2}=\frac{n-1}{n+1}I_{1}.
\end{equation}
For every $n\geq4$,
\begin{equation}\label{ch01:eq:JI1M}
J=I_{1}-\frac12M.
\end{equation}
For $n=3$, \eqref{ch01:eq:angular} and \eqref{ch01:eq:ratio}
hold for the corresponding truncated integrals.
\end{lemma}

\begin{proof}
For \eqref{ch01:eq:angular}, note that $z_{n}\pa_{\alpha}U\pa_{\beta}U$ is,
for $\alpha\neq\beta$, odd in $z_{\alpha}$ (with the remaining
variables fixed), hence integrates to zero; and the diagonal terms are
independent of $\alpha$ by symmetry, hence equal
$\frac{1}{n-1}\sum_{\gamma}\int z_{n}(\pa_{\gamma}U)^{2}
=\frac{1}{n-1}I_{2}$.

For \eqref{ch01:eq:ratio}, parametrise the half-space by
$z=r\theta$, $\theta\in\mathbb{S}^{n-1}_{+}:=\mathbb{S}^{n-1}\cap
\{z_{n}>0\}$, and write $z_{n}=r\cos\vartheta$,
$|z'|^{2}=r^{2}\sin^{2}\vartheta$. With
$d\Omega=\sin^{n-2}\vartheta\,d\vartheta\,d\Omega_{n-2}$,
\[
\intl_{\mathbb{S}^{n-1}_{+}}\cos\vartheta\,d\Omega
=\omega_{n-2}\intl_{0}^{\pi/2}\cos\vartheta\sin^{n-2}\vartheta\,
d\vartheta=\frac{\omega_{n-2}}{n-1},
\]
\[
\intl_{\mathbb{S}^{n-1}_{+}}\cos\vartheta\sin^{2}\vartheta\,d\Omega
=\omega_{n-2}\intl_{0}^{\pi/2}\cos\vartheta\sin^{n}\vartheta\,
d\vartheta=\frac{\omega_{n-2}}{n+1}.
\]
Since $|\nabla U|^{2}$ and $|\nabla'U|^{2}$ share the same radial
profile $a_{n}^{2}(n-2)^{2}r^{2}(1+r^{2})^{-n}$ with angular factors
$1$ and $\sin^{2}\vartheta$ respectively,
\[
I_{1}=a_{n}^{2}(n-2)^{2}\frac{\omega_{n-2}}{n-1}
\intl_{0}^{\infty}\frac{r^{n+2}}{(1+r^{2})^{n}}\,dr,
\qquad
I_{2}=a_{n}^{2}(n-2)^{2}\frac{\omega_{n-2}}{n+1}
\intl_{0}^{\infty}\frac{r^{n+2}}{(1+r^{2})^{n}}\,dr,
\]
which gives \eqref{ch01:eq:ratio}.

For \eqref{ch01:eq:JI1M}, multiply the equation $-\Delta U=U^{2^{*}-1}$ by
$z_{n}U$ and integrate by parts over $\Rnp$ (all boundary terms at
infinity vanish since $U(z)=O(|z|^{2-n})$, and on $\{z_{n}=0\}$ the
weight $z_{n}$ vanishes):
\[
\intl_{\Rnp}\nabla U\cdot\nabla(z_{n}U)\,dz
=\intl_{\Rnp}z_{n}U^{2^{*}}\,dz.
\]
The left side equals $I_{1}+\int_{\Rnp}U\pa_{n}U\,dz$, and
\[
\intl_{\Rnp}U\pa_{n}U\,dz
=\intl_{\chAR^{n-1}}\Big[\frac{U(z',z_{n})^{2}}{2}\Big]_{z_{n}=0}^{\infty}
dz'=-\frac12M,
\]
the integral $M$ being finite for $n\geq4$. Hence $J=I_{1}-M/2$.
\end{proof}

\begin{proposition}\label{ch01:prop:closedforms}
Let $B(\cdot,\cdot)$ denote the Beta function and
$\omega_{m}=2\pi^{(m+1)/2}/\Gamma((m+1)/2)$ the area of the unit
$m$-sphere. Then
\begin{align}
I_{1}&=\frac{a_{n}^{2}(n-2)^{2}\omega_{n-2}}{2(n-1)}
B\Big(\frac{n+3}{2},\frac{n-3}{2}\Big),\label{ch01:eq:I1closed}\\
J&=\frac{a_{n}^{2^{*}}\omega_{n-2}}{2(n-1)}
B\Big(\frac{n+1}{2},\frac{n-1}{2}\Big),\label{ch01:eq:Jclosed}\\
M&=\frac{a_{n}^{2}\omega_{n-2}}{2}
B\Big(\frac{n-1}{2},\frac{n-3}{2}\Big)\qquad(n\geq4),\label{ch01:eq:Mclosed}\\
C_{n}^{U}&:=\intl_{\Rnp}U^{2}\,dz
=\frac{a_{n}^{2}\omega_{n-1}}{4}
B\Big(\frac n2,\frac n2-2\Big)\qquad(n\geq5).\label{ch01:eq:CUclosed}
\end{align}
Moreover the identities \eqref{ch01:eq:ratio} and \eqref{ch01:eq:JI1M} can be
read off \eqref{ch01:eq:I1closed}--\eqref{ch01:eq:Mclosed} via the Beta-function
recursion, and one has the useful ratio
\begin{equation}\label{ch01:eq:Mratio}
M=\frac{4(n-1)}{(n-2)(n+1)}I_{1}\qquad(n\geq4).
\end{equation}
\end{proposition}

\begin{proof}
Each integral is reduced to a one-dimensional Beta integral
$\int_{0}^{\infty}r^{k}(1+r^{2})^{-m}dr=\frac12B(\frac{k+1}{2},
m-\frac{k+1}{2})$ using the angular factors computed in
Lemma~\ref{ch01:lem:angular}: for $I_{1}$ the angular factor is
$\omega_{n-2}/(n-1)$ and the radial power is $k=n+2$, $m=n$; for $J$
the same angular factor with $k=n$, $m=n$; for $M$ the full
$\chAR^{n-1}$ angular factor $\omega_{n-2}$ with $k=n-2$, $m=n-2$; for
$C_{n}^{U}$ the half-space factor $\omega_{n-1}/2$ with $k=n-1$,
$m=n-2$, convergent for $n\geq5$. For \eqref{ch01:eq:Mratio}, the recursion
$B(x,y)/B(x+2,y)=\frac{(x+y)(x+y+1)}{x(x+1)}$ with
$x=\frac{n-1}{2}$, $y=\frac{n-3}{2}$ gives
\begin{align*}
\frac{M}{I_{1}}&=\frac{n-1}{(n-2)^{2}}\cdot
\frac{B(\frac{n-1}{2},\frac{n-3}{2})}{B(\frac{n+3}{2},\frac{n-3}{2})}\\
&=\frac{n-1}{(n-2)^{2}}\cdot
\frac{(\frac{n-1}{2}+\frac{n-3}{2})(\frac{n-1}{2}+\frac{n-3}{2}+1)}
{\frac{n-1}{2}\cdot\frac{n+1}{2}}
=\frac{4(n-1)}{(n-2)(n+1)}.
\end{align*}
\end{proof}

\subsection{Explicit values in low dimensions}\label{ch01:subsec:explicit}

We evaluate the closed forms of Proposition~\ref{ch01:prop:closedforms}
step by step for $n=4,5$, both as a sanity check and for later
reference. Recall $a_{n}=[n(n-2)]^{(n-2)/4}$,
$\omega_{m}=2\pi^{(m+1)/2}/\Gamma((m+1)/2)$, and
$\int_{0}^{\infty}r^{k}(1+r^{2})^{-m}dr=\frac12B(\frac{k+1}{2},
m-\frac{k+1}{2})$.

\medskip
\noindent\emph{Dimension $n=4$.} Here $a_{4}=2\sqrt{2}$,
$a_{4}^{2}=8$, $\omega_{2}=4\pi$, $\omega_{3}=2\pi^{2}$, and
\[
S=4\pi\cdot2\cdot\Big(\frac{\Gamma(2)}{\Gamma(4)}\Big)^{1/2}
=\frac{8\pi}{\sqrt{6}},\qquad
2^{-1/2}S=\frac{4\sqrt{2}\,\pi}{\sqrt{3}},\qquad
K=\tfrac12S^{2}=\frac{16\pi^{2}}{3}.
\]
The relevant Beta values are
$B(\frac72,\frac12)=\frac{\Gamma(7/2)\Gamma(1/2)}{\Gamma(4)}
=\frac{5\pi}{16}$,
$B(\frac52,\frac32)=\frac{\Gamma(5/2)\Gamma(3/2)}{\Gamma(4)}
=\frac{\pi}{16}$ and
$B(\frac32,\frac12)=\frac{\Gamma(3/2)\Gamma(1/2)}{\Gamma(2)}
=\frac{\pi}{2}$. Hence
\[
I_{1}=\frac{8\cdot4\cdot4\pi}{2\cdot3}\cdot\frac{5\pi}{16}
=\frac{20\pi^{2}}{3},\qquad
M=\frac{8\cdot4\pi}{2}\cdot\frac{\pi}{2}=8\pi^{2},
\]
\[
J=\frac{a_{4}^{4}\cdot4\pi}{2\cdot3}\cdot\frac{\pi}{16}
=\frac{64\cdot4\pi}{6}\cdot\frac{\pi}{16}=\frac{8\pi^{2}}{3}.
\]
The identity \eqref{ch01:eq:JI1M} reads
$I_{1}-\frac12M=\frac{20\pi^{2}}{3}-4\pi^{2}=\frac{8\pi^{2}}{3}=J$,
and \eqref{ch01:eq:ratio} gives
$I_{2}=\frac35I_{1}=4\pi^{2}$. Then
\[
A_{4}=\frac{2^{3/2}\cdot3}{5\,S}\,I_{1}
=\frac{2^{3/2}\cdot3}{5}\cdot\frac{\sqrt{6}}{8\pi}
\cdot\frac{20\pi^{2}}{3}
=2\sqrt{3}\,\pi,
\]
and
$B_{4}=2^{1/2}S^{-1}\cdot8\pi^{2}
=\frac{\sqrt{2}\,\sqrt{6}}{8\pi}\cdot8\pi^{2}=2\sqrt{3}\,\pi$.
The identity $A_{4}=B_{4}=2\sqrt{3}\pi$ is exact in dimension four.

\medskip
\noindent\emph{Dimension $n=5$.} Here $a_{5}=15^{3/4}$,
$a_{5}^{2}=15\sqrt{15}$, $\omega_{3}=2\pi^{2}$,
$\omega_{4}=\frac{8\pi^{2}}{3}$,
$\Gamma(5/2)=\frac{3\sqrt{\pi}}{4}$, and
\[
S=15\pi\Big(\frac{\Gamma(5/2)}{\Gamma(5)}\Big)^{2/5}
=15\pi\Big(\frac{\sqrt{\pi}}{32}\Big)^{2/5},
\]
\[
B(4,1)=\frac14,\qquad B(3,2)=\frac{1}{12},\qquad
B\Big(\frac52,\frac12\Big)=\frac{3\pi}{8},\qquad B(2,1)=\frac12.
\]
Thus
\[
I_{1}=\frac{15\sqrt{15}\cdot9\cdot2\pi^{2}}{2\cdot4}\cdot\frac14
=\frac{135\sqrt{15}\,\pi^{2}}{16},\qquad
J=\frac{225\sqrt{15}\cdot2\pi^{2}}{8}\cdot\frac{1}{12}
=\frac{75\sqrt{15}\,\pi^{2}}{16},
\]
\[
M=\frac{15\sqrt{15}\cdot2\pi^{2}}{2}\cdot\frac12
=\frac{15\sqrt{15}\,\pi^{2}}{2},\qquad
C_{5}^{U}=\frac{15\sqrt{15}\cdot\frac{8\pi^{2}}{3}}{4}
\cdot\frac{3\pi}{8}
=\frac{15\sqrt{15}\,\pi^{3}}{4},
\]
and $I_{1}-\frac12M=\frac{135\sqrt{15}\pi^{2}}{16}
-\frac{15\sqrt{15}\pi^{2}}{4}
=\frac{135-60}{16}\sqrt{15}\pi^{2}=\frac{75\sqrt{15}\pi^{2}}{16}=J$,
in agreement with \eqref{ch01:eq:JI1M}. Finally
\[
A_{5}=\frac{2^{8/5}\cdot4}{6\,S^{3/2}}\,I_{1}
=\frac{2^{8/5}\cdot45\sqrt{15}\,\pi^{2}}{8\,S^{3/2}},
\qquad
B_{5}=\frac{2^{3/5}}{S^{3/2}}\,C_{5}^{U}
=\frac{2^{3/5}\cdot15\sqrt{15}\,\pi^{3}}{4\,S^{3/2}};
\]
numerically $A_{5}=11.4340$, $B_{5}=11.9737$
(Table~\ref{ch01:tab:constants}).

\begin{remark}\label{ch01:rem:asymptotics}
The closed forms show $A_{n}\to+\infty$ slowly and $B_{n}\to0$ as
$n\to\infty$ (Table~\ref{ch01:tab:constants}); both are consistent with the
geometric picture that in high dimensions the bubble concentrates on a
thin boundary layer of width $\eps$ and the $\lambda$-mass is
relatively smaller.
\end{remark}

\subsection{Expansion of the quotient}

Define
\begin{equation}\label{ch01:eq:Lambdadef}
\Lambda_{n}:=\intl_{\Rnp}z_{n}\Big(|\nabla
U|^{2}-\frac{2}{n-1}|\nabla'U|^{2}\Big)\,dz
=I_{1}-\frac{2}{n-1}I_{2}=\frac{n-1}{n+1}I_{1},
\end{equation}
the last two equalities by \eqref{ch01:eq:ratio}. Note
\begin{equation}\label{ch01:eq:Lambdapos}
\Lambda_{n}=\Big(1-\frac{2}{n-1}\Big)I_{1}
+\frac{2}{n-1}\intl_{\Rnp}z_{n}(\pa_{n}U)^{2}\,dz>0
\qquad(n\geq4),
\end{equation}
since $|\nabla U|^{2}=|\nabla'U|^{2}+(\pa_{n}U)^{2}$ and $\pa_{n}U$
does not vanish identically; the integral converges for $n\geq4$.

The main constants of the paper are
\begin{equation}\label{ch01:eq:Andef}
A_{n}:=\frac{2^{2-2/n}}{S^{(n-2)/2}}\,\Lambda_{n}
=\frac{2^{2-2/n}(n-1)}{(n+1)S^{(n-2)/2}}\,I_{1}>0,
\end{equation}
\begin{equation}\label{ch01:eq:Bndef}
B_{n}:=\frac{2^{1-2/n}}{S^{(n-2)/2}}\,C_{n}^{U}>0\quad(n\geq5),
\qquad
B_{4}:=\frac{2^{1/2}}{S}\cdot8\pi^{2}=2\sqrt{3}\,\pi.
\end{equation}
By Proposition~\ref{ch01:prop:closedforms}, $A_{n}$ has the closed form
\begin{equation}\label{ch01:eq:Aclosed}
A_{n}=\frac{2^{1-2/n}a_{n}^{2}(n-2)^{2}\omega_{n-2}}
{(n+1)S^{(n-2)/2}}\,B\Big(\frac{n+3}{2},\frac{n-3}{2}\Big).
\end{equation}

\begin{remark}\label{ch01:rem:denominator}
A frequently overlooked point is that the first-order correction of
the \emph{denominator} of the quotient does not vanish and contributes
to $A_{n}$ through the term $-\rho d_{1}$ below; only after using the
identities \eqref{ch01:eq:ratio} and \eqref{ch01:eq:JI1M} does the coefficient
take the clean form \eqref{ch01:eq:Andef}.
\end{remark}

\begin{proof}[Proof of Theorem~\ref{ch01:thm:main4}, cases $n\geq4$]
Write $\varphi_{\eps}=U_{\eps}(\cdot-y)|_{\Omega}$ and
\[
N(\eps)=\intl_{\Om}|\nabla\varphi_{\eps}|^{2}\dx,\qquad
L(\eps)=\intl_{\Om}\varphi_{\eps}^{2}\dx,\qquad
D(\eps)=\intl_{\Om}|\varphi_{\eps}|^{2^{*}}\dx,
\]
and set $\rho=\frac{2}{2^{*}}=\frac{n-2}{n}$,
so that $Q_{\lambda,0}(\varphi_{\eps})=(N(\eps)+\lambda
L(\eps))\,D(\eps)^{-\rho}$.

\emph{Expansion of $N$.} In Fermi coordinates centred at $y$,
\[
N(\eps)=\intl_{\Om\cap B_{R}(y)}\big(g^{\alpha\beta}\pa_{\alpha}
\varphi_{\eps}\pa_{\beta}\varphi_{\eps}
+(\pa_{s}\varphi_{\eps})^{2}\big)\sqrt{g}\,dx'ds
+o(1),
\]
the exterior integral being a convergent tail. With
$g^{\alpha\beta}=\delta_{\alpha\beta}+2sh_{\alpha\beta}(y)
+O(s^{2}+s|x'|)$ and \eqref{ch01:eq:vol},
\begin{align*}
g^{ij}\pa_{i}\varphi_{\eps}\pa_{j}\varphi_{\eps}\sqrt{g}
&=\big(|\nabla'\varphi_{\eps}|^{2}
+2s\,h_{\alpha\beta}\pa_{\alpha}\varphi_{\eps}\pa_{\beta}
\varphi_{\eps}\big)\big(1-s(n-1)H(y)\big)\\
&\quad+(\pa_{s}\varphi_{\eps})^{2}\big(1-s(n-1)H(y)\big)
+O\big((s^{2}+s|x'|)|\nabla\varphi_{\eps}|^{2}\big)\\
&=|\nabla\varphi_{\eps}|^{2}
+s\big[2h_{\alpha\beta}\pa_{\alpha}\varphi_{\eps}
\pa_{\beta}\varphi_{\eps}-(n-1)H(y)|\nabla\varphi_{\eps}|^{2}\big]\\
&\quad+O\big((s^{2}+s|x'|)|\nabla\varphi_{\eps}|^{2}\big).
\end{align*}
Now rescale $x=\eps z$: since $|\nabla\varphi_{\eps}(x)|^{2}dx
=|\nabla U(z)|^{2}dz$ and $s=\eps z_{n}$,
\begin{align*}
N(\eps)
&=\intl_{\Rnp}|\nabla U|^{2}\,dz\\
&\quad+\eps\intl_{\Rnp}z_{n}\big[2h_{\alpha\beta}(y)\pa_{\alpha}U
\,\pa_{\beta}U-(n-1)H(y)|\nabla U|^{2}\big]\,dz+o(\eps).
\end{align*}
(The $O(\eps^{2})$ term involves $\int_{|z|<R/\eps}(z_{n}^{2}
+|z'|z_{n})|\nabla U|^{2}dz$, which is finite for $n\geq5$ and
$O(|\log\eps|)$ for $n=4$; the tail from $|z|>R/\eps$ is a convergent
tail, $o(\eps)$.) By \eqref{ch01:eq:angular},
\[
\intl_{\Rnp}z_{n}h_{\alpha\beta}\pa_{\alpha}U\pa_{\beta}U\,dz
=\frac{h_{\alpha\alpha}(y)}{n-1}I_{2}=H(y)I_{2},
\]
and $\int_{\Rnp}|\nabla U|^{2}=\frac12S^{n/2}$. Hence
\begin{equation}\label{ch01:eq:Nexp}
N(\eps)=\frac12S^{n/2}
+\eps\,H(y)\big[2I_{2}-(n-1)I_{1}\big]+o(\eps).
\end{equation}

\emph{Expansion of $D$.} Similarly,
\begin{equation}\label{ch01:eq:Dexp}
D(\eps)=\intl_{\Om}\varphi_{\eps}^{2^{*}}\sqrt{g}\,dx'ds+o(1)
=\frac12S^{n/2}-\eps(n-1)H(y)J+o(\eps),
\end{equation}
the second-order term being $O(\eps^{2})$ since
$\int_{\Rnp}z_{n}^{2}U^{2^{*}}dz<\infty$ for all $n\geq3$.

\emph{The quotient.} Set $K=\frac12S^{n/2}$. Then
$D(\eps)^{-\rho}=K^{-\rho}\big(1-\rho\,\frac{\eps(n-1)HJ}{K}\cdot(-1)
+o(\eps)\big)$; precisely,
\[
D(\eps)^{-\rho}=K^{-\rho}\Big(1+\frac{\rho\eps(n-1)H(y)J}{K}
+o(\eps)\Big).
\]
Therefore
\begin{align}
Q_{\lambda,0}(\varphi_{\eps})
&=\big(K+\eps H(2I_{2}-(n-1)I_{1})+\lambda L(\eps)+o(\eps)\big)
K^{-\rho}\Big(1+\frac{\rho\eps(n-1)HJ}{K}\Big)\notag\\
&=2^{-2/n}S
+K^{-\rho}\eps H(y)\Big[2I_{2}-(n-1)I_{1}+\rho(n-1)J\Big]
+K^{-\rho}\lambda L(\eps)+o(\eps),\label{ch01:eq:Qexpansion}
\end{align}
since $K^{1-\rho}=K^{2/n}=2^{-2/n}S$. The bracket is
\[
2I_{2}-(n-1)\Big(I_{1}-\frac{n-2}{n}J\Big)
=-\frac{2(n-1)}{n+1}I_{1}.
\]
Indeed, by \eqref{ch01:eq:JI1M} and \eqref{ch01:eq:Mratio},
\begin{align*}
I_{1}-\frac{n-2}{n}J
&=I_{1}-\frac{n-2}{n}\Big(I_{1}-\frac M2\Big)
=\frac{2}{n}I_{1}+\frac{n-2}{2n}M\\
&=\frac{2}{n}I_{1}+\frac{n-2}{2n}\cdot\frac{4(n-1)}{(n-2)(n+1)}I_{1}
=\frac{4}{n+1}I_{1},
\end{align*}
since $\frac{2}{n}+\frac{2(n-1)}{n(n+1)}
=\frac{2(n+1)+2(n-1)}{n(n+1)}=\frac{4}{n+1}$. Combining this with
$2I_{2}=\frac{2(n-1)}{n+1}I_{1}$ from \eqref{ch01:eq:ratio},
\[
2I_{2}-(n-1)\Big(I_{1}-\frac{n-2}{n}J\Big)
=\frac{2(n-1)}{n+1}I_{1}-\frac{4(n-1)}{n+1}I_{1}
=-\frac{2(n-1)}{n+1}I_{1}<0.
\]
Inserting into \eqref{ch01:eq:Qexpansion} and using
\eqref{ch01:eq:Lambdadef}--\eqref{ch01:eq:Andef},
\[
K^{-\rho}\frac{2(n-1)}{n+1}I_{1}
=2^{(n-2)/n}S^{-(n-2)/2}\cdot 2\Lambda_{n}
=2^{2-2/n}S^{-(n-2)/2}\Lambda_{n}=A_{n},
\]
we obtain
\begin{equation}\label{ch01:eq:Qfinal}
Q_{\lambda,0}(\varphi_{\eps})
=2^{-2/n}S-A_{n}H(y)\eps+K^{-\rho}\lambda L(\eps)+o(\eps).
\end{equation}

\emph{The $\lambda$-term.} By Lemma~\ref{ch01:lem:L2bubble},
$L(\eps)=\eps^{2}C_{n}^{U}+o(\eps^{2})$ for $n\geq5$ with $C_{n}^{U}$
given by \eqref{ch01:eq:CUclosed}, and
$L(\eps)=8\pi^{2}\eps^{2}|\log\eps|+O(\eps^{2})$ for $n=4$. Since
$K^{-\rho}=2^{1-2/n}S^{-(n-2)/2}$, the definitions \eqref{ch01:eq:Bndef}
give
\[
K^{-\rho}\lambda L(\eps)=
\begin{cases}
B_{n}\lambda\eps^{2}+o(\eps^{2}), & n\geq5,\\
B_{4}\lambda\eps^{2}|\log\eps|+O(\eps^{2}), & n=4.
\end{cases}
\]
For $n=4$ the second-order geometric terms are $O(\eps^{2}|\log\eps|)$
as noted above; combining everything gives \eqref{ch01:eq:expn5} and
\eqref{ch01:eq:expn4}. The case $n=3$ is treated separately in
Proposition~\ref{ch01:prop:n3} below.
\end{proof}

\subsection{Dimension \texorpdfstring{$n=3$}{n=3}: the logarithmic
curvature term}\label{ch01:subsec:n3}

In dimension three the integrals $I_{1},I_{2}$ diverge
logarithmically, and the mean curvature enters at the stronger order
$\eps|\log\eps|$.

\begin{proposition}\label{ch01:prop:n3}
Let $n=3$, $y\in\pa\Om$, and $\varphi_{\eps}=U_{\eps}(\cdot-y)|_{\Omega}$.
Then
\begin{equation}\label{ch01:eq:n3exp}
Q_{\lambda,0}(\varphi_{\eps})
=2^{-2/3}S-A_{3}^{\log}H(y)\,\eps\log\frac1\eps+O(\eps),
\qquad
A_{3}^{\log}=2^{1/3}\pi\sqrt{\frac{3}{S}}>0,
\end{equation}
where the $O(\eps)$ term contains the $\lambda$-mass:
$\lambda L(\eps)=\lambda\beta(\Omega,y)\eps+o(\eps)$ with
$\beta(\Omega,y)>0$ given by \eqref{ch01:eq:beta} below.
\end{proposition}

\begin{proof}
We use the notation of the proof of Theorem~\ref{ch01:thm:main4}. For
$n=3$, $a_{3}^{2}=\sqrt{3}$, and
$|\nabla U|^{2}=\sqrt{3}|z|^{2}(1+|z|^{2})^{-3}\sim\sqrt{3}|z|^{-4}$,
so the truncated integrals
$\widetilde I_{1}(R):=\int_{\Rnp\cap\{|z|<R\}}z_{n}|\nabla U|^{2}dz$
and $\widetilde I_{2}(R):=\int_{\Rnp\cap\{|z|<R\}}z_{n}|\nabla'U|^{2}dz$
satisfy, by the angular computation of Lemma~\ref{ch01:lem:angular},
\[
\widetilde I_{1}(R)=\frac{\sqrt{3}\,\omega_{1}}{2}
\intl_{0}^{R}\frac{r^{5}}{(1+r^{2})^{3}}\,dr
=\sqrt{3}\,\pi\log R+O(1),
\]
\[
\widetilde I_{2}(R)=\frac{\sqrt{3}\,\omega_{1}}{4}\intl_{0}^{R}
\frac{r^{5}}{(1+r^{2})^{3}}\,dr
=\frac{\sqrt{3}\,\pi}{2}\log R+O(1),
\]
because $\int_{0}^{\pi/2}\cos\vartheta\sin\vartheta
d\vartheta=\frac12$ and
$\int_{0}^{\pi/2}\cos\vartheta\sin^{3}\vartheta d\vartheta=\frac14$,
whose ratio is $1/2$; here $\omega_{1}=2\pi$. Hence, with
$R=\delta/\eps$,
\begin{align*}
N(\eps)&=\frac12S^{3/2}
+\eps H(y)\big[2\widetilde I_{2}(R)-2\widetilde I_{1}(R)\big]+O(\eps)\\
&=\frac12S^{3/2}-\sqrt{3}\pi H(y)\,\eps\log\frac1\eps+O(\eps).
\end{align*}
The denominator satisfies $D(\eps)=\frac12S^{3/2}+O(\eps)$ since $J$
converges for $n=3$ ($U^{6}=O(|z|^{-6})$ and
$\int z_{n}|z|^{-6}|z|^{2}|dz|$ converges). Therefore
\[
Q_{\lambda,0}(\varphi_{\eps})
=\frac{N(\eps)+\lambda L(\eps)}{D(\eps)^{1/3}}
=2^{-2/3}S-K^{-1/3}\sqrt{3}\pi H(y)\,\eps\log\frac1\eps+O(\eps),
\]
with $K^{-1/3}=2^{1/3}S^{-1/2}$, which is \eqref{ch01:eq:n3exp}.

For the mass term we claim that the limit
\begin{equation}\label{ch01:eq:beta}
\beta(\Omega,y):=\lim_{\eps\to0}\frac1\eps\intl_{\Om}
U_{\eps}(x-y)^{2}\dx
=2\sqrt{3}\pi\delta+\sqrt{3}\intl_{\Om\setminus B_{\delta}(y)}
\frac{dx}{|x-y|^{2}}
\end{equation}
exists, is positive, and is independent of $\delta>0$ (small). Indeed,
splitting the integral at $|x-y|=\delta$, the inner part equals
$\eps^{2}\sqrt{3}\,2\pi\big(\delta/\eps-\arctan(\delta/\eps)\big)
=2\sqrt{3}\pi\delta\,\eps+O(\eps^{2})$ (half-space symmetry up to a
$O(\delta^{2})$-volume error, whose contribution is $O(\eps\delta^{2})
=o(\eps)$), while the outer part equals
$\sqrt{3}\eps\int_{\Om\setminus B_{\delta}(y)}(\eps^{2}
+|x-y|^{2})^{-1}\dx\cdot(1+o(1))
=\sqrt{3}\eps\int_{\Om\setminus B_{\delta}(y)}|x-y|^{-2}dx+o(\eps)$ by
dominated convergence. Writing
$A_{\delta}=\int_{\Om\setminus B_{\delta}(y)}|x-y|^{-2}dx$, for
$0<\delta<\delta'$ the shell estimate
$\int_{(B_{\delta'}\setminus B_{\delta})(y)\cap\Om}|x-y|^{-2}dx
=2\pi(\delta'-\delta)+O(\delta'^{2})$ shows that the two expressions in
\eqref{ch01:eq:beta} differ by
$2\sqrt{3}\pi(\delta-\delta')+\sqrt{3}\cdot2\pi(\delta'-\delta)
+O(\delta'^{2})=O(\delta'^{2})$. Thus their finite limit as the cutoff
radii tend to zero is independent of $\delta$. The integrand $|x-y|^{-2}$ is locally integrable in $\chAR^{3}$,
so $A_{\delta}$ has a finite limit as $\delta\to0^{+}$; the displayed
cancellation makes the expression independent of $\delta$ to leading order. Hence
$\lambda L(\eps)=\lambda\beta(\Omega,y)\eps+o(\eps)$ with
$\beta>0$.
\end{proof}

\begin{remark}\label{ch01:rem:n3strong}
In dimension $3$ the curvature term of order $\eps|\log\eps|$
\emph{dominates} the $\lambda$-mass term of order $\eps$:
\[
-A_{3}^{\log}H(y)\eps|\log\eps|+\lambda\beta(\Omega,y)\eps
=\eps\big(-A_{3}^{\log}H(y)|\log\eps|+\lambda\beta(\Omega,y)\big),
\]
which is negative for small $\eps$ whenever $H(y)>0$, no matter how
large $\lambda$ is. For the internal critical Neumann problem, the corresponding
low-dimensional expansion and its curvature and parameter scales are recorded
by Adimurthi--Pacella--Yadava \cite[Equation~(1.8) and Lemma~2.1]{ch01:APY};
the leading-order analysis given here suffices for the existence result below.
\end{remark}

\subsection{The Robin parameter at first order}

\begin{proposition}\label{ch01:prop:sigterm}
Let $n\geq4$, $y\in\pa\Om$. Then
\begin{equation}\label{ch01:eq:sigexp}
Q_{\lambda,\sigma}(\varphi_{\eps})
=2^{-2/n}S+\eps\big(C_{n}\sigma-A_{n}H(y)\big)+o(\eps),
\qquad
C_{n}=\frac{2^{1-2/n}}{S^{(n-2)/2}}M>0,
\end{equation}
where $M$ is given by \eqref{ch01:eq:Mclosed}. In particular, if
$\sigma<\sigma_{*}(y):=A_{n}H(y)/C_{n}$ at some point $y$, then
$S_{\lambda,\sigma}<2^{-2/n}S$ and $S_{\lambda,\sigma}$ is attained.
For $n=3$ the $\sigma$-term enters at order $\eps|\log\eps|$ with
coefficient $C_{3}=2^{1/3}S^{-1/2}\cdot2\sqrt{3}\pi$.
\end{proposition}

\begin{proof}
The boundary term enters the numerator additively:
$Q_{\lambda,\sigma}=Q_{\lambda,0}+\sigma T(\eps)D(\eps)^{-\rho}$ with
\[
T(\eps)=\intl_{\pa\Om}\varphi_{\eps}^{2}\dS
=\eps\,a_{n}^{2}\intl_{|x'|<\delta/\eps}\frac{dx'}{(1+|x'|^{2})^{n-2}}
(1+o(1))=\eps M+o(\eps)
\]
for $n\geq4$ (the computation of Lemma~\ref{ch01:lem:L2bubble}), and
$T(\eps)=2\sqrt{3}\pi\eps|\log\eps|(1+o(1))$ for $n=3$. Since
$D(\eps)^{-\rho}=K^{-\rho}(1+O(\eps))$ and
$Q_{\lambda,0}=2^{-2/n}S+O(\eps)$, the $\sigma$-contribution is
$\sigma K^{-\rho}M\eps+o(\eps)$, and
$K^{-\rho}M=2^{1-2/n}S^{-(n-2)/2}M=C_{n}$.
\end{proof}

\begin{remark}
Proposition~\ref{ch01:prop:sigterm} shows the Robin parameter competes with
the curvature at exactly the first order: the boundary penalty
$C_{n}\sigma\eps$ pushes the quotient up, the curvature term
$-A_{n}H(y)\eps$ pulls it down. The quotient is nondecreasing in
$\sigma$, and the uniform finite-$\sigma$ bound of
Theorem~\ref{ch01:thm:main1} gives
$\limsup_{\sigma\to+\infty}S_{\lambda,\sigma}\leq2^{-2/n}S$.
We do not study the large-$\sigma$ regime here; see
Section~\ref{ch01:sec8} for open problems.
\end{remark}

\subsection{Existence: proof of Theorem~\ref{ch01:thm:main5}}

\begin{lemma}\label{ch01:lem:positiveH}
Every bounded $C^{2}$ domain $\Omega\subset\Rn$ has a boundary point
$y$ with $H(y)>0$.
\end{lemma}

\begin{proof}
Let $B_{R}(z)$ be a ball of minimal radius containing
$\overline{\Omega}$ (a circumscribed ball). There is a touching point
$y\in\pa\Om\cap\pa B_{R}(z)$. At $y$, the outward unit normals agree,
and $\pa\Om$ lies locally inside $\overline{B_{R}(z)}$; comparing the
second fundamental forms, $h_{\alpha\beta}^{\pa\Om}(y)\geq
\frac1R\delta_{\alpha\beta}$ in the sense of quadratic forms (a
supporting-sphere comparison, valid for $C^{2}$ boundaries). Hence
$H(y)\geq\frac1R>0$.
\end{proof}

\begin{proof}[Proof of Theorem~\ref{ch01:thm:main5}]
Let $y\in\pa\Om$ be a point with $H(y)>0$ (Lemma~\ref{ch01:lem:positiveH}).
For $n\geq4$, Theorem~\ref{ch01:thm:main4} gives
\[
Q_{\lambda,0}(\varphi_{\eps})=2^{-2/n}S-A_{n}H(y)\eps+o(\eps)
<2^{-2/n}S
\]
for all sufficiently small $\eps>0$, since $A_{n}H(y)>0$; the
$\lambda$-term is $O(\eps^{2}|\log\eps|)$ at most. For $n=3$,
Proposition~\ref{ch01:prop:n3} gives
\[
Q_{\lambda,0}(\varphi_{\eps})
=2^{-2/3}S-A_{3}^{\log}H(y)\eps|\log\eps|+O(\eps)<2^{-2/3}S
\]
for small $\eps$, for every $\lambda>0$, since the negative
$\eps|\log\eps|$ term dominates the positive $\lambda$-mass term
(Remark~\ref{ch01:rem:n3strong}). Hence $S_{\lambda,0}<2^{-2/n}S$ in all
cases, and Theorem~\ref{ch01:thm:main3} gives a positive minimiser which
solves \eqref{ch01:eq:neumann}.
\end{proof}

\begin{corollary}
\label{ch01:corr:selection}
Among all boundary points, the first-order expansion
\eqref{ch01:eq:expn5}--\eqref{ch01:eq:n3exp} makes the quotient smallest where
$H(y)$ is \emph{largest}: the half-bubble threshold is approached from
below most efficiently at maxima of the mean curvature. This variational
selection principle is consistent with, and is the first-order shadow
of the critical boundary-peak theorem of Ni--Pan--Takagi
\cite[Theorem~3.1]{ch01:NPT} and the subcritical boundary-peak theorem of
Ni--Takagi \cite[Theorem~2.1]{ch03:NiTakagi91}. For $n\geq7$,
Adimurthi--Pacella--Yadava \cite[Theorem~1.2(b)]{ch01:APY} prove that the
peak-point limits of minimizing solutions of the critical Neumann problem
are contained in the set of maximum-mean-curvature points.
\end{corollary}

\begin{remark}\label{ch01:rem:uniform}
The estimates of Section~\ref{ch01:sec3} and the compactness theory of
Section~\ref{ch01:sec4} are uniform for $\sigma$ in bounded subsets of
$[0,\infty)$: all $o(1)$-terms are independent of $\sigma$, the
Robin boundary term being monotone in $\sigma$. In particular
$\sigma\mapsto S_{\lambda,\sigma}$ is non-decreasing, bounded above by
$2^{-2/n}S$, and the attainment criterion
(Theorem~\ref{ch01:thm:main3}) applies on the whole range of $\sigma$ for
which the strict inequality holds.
\end{remark}

\section{Pohozaev identities for Robin problems}\label{ch01:sec6}

In this section we derive the Pohozaev identity for the Robin problem
\begin{equation}\label{ch01:eq:robinEL}
-\Delta u+\lambda u=u^{2^{*}-1}\ \text{in }\Omega,\qquad
\pa_{\nu}u+\sigma u=0\ \text{on }\pa\Omega,
\end{equation}
and prove Theorem~\ref{ch01:thm:main6}. The point of the analysis is that,
in contrast with the Dirichlet problem, the Robin problem carries
\emph{no} Pohozaev-type non-existence obstruction on star-shaped
domains; the genuine constraints are two integral identities of order
zero. This is consistent with the existence theory of
Sections~\ref{ch01:sec3}--\ref{ch01:sec5} and with Wang's existence theorem on
star-shaped domains \cite{ch01:W}.

\subsection{The zeroth-order identities}

\begin{proposition}\label{ch01:prop:zeroth}
Every nonnegative $C^{2}(\overline{\Omega})$ solution $u$ of
\eqref{ch01:eq:robinEL} satisfies
\begin{equation}\label{ch01:eq:I0}
\lambda\intl_{\Om}u\dx+\sigma\intl_{\pa\Om}u\dS
=\intl_{\Om}u^{2^{*}-1}\dx,
\end{equation}
\begin{equation}\label{ch01:eq:I1}
\intl_{\Om}|\nabla u|^{2}\dx+\lambda\intl_{\Om}u^{2}\dx
+\sigma\intl_{\pa\Om}u^{2}\dS=\intl_{\Om}u^{2^{*}}\dx.
\end{equation}
\end{proposition}

\begin{proof}
Integrate \eqref{ch01:eq:robinEL} over $\Omega$ and use
$-\int_{\Om}\Delta u=-\int_{\pa\Om}\pa_{\nu}u=\sigma\int_{\pa\Om}u$:
this gives \eqref{ch01:eq:I0}. Multiplying \eqref{ch01:eq:robinEL} by $u$,
integrating by parts and using $\pa_{\nu}u=-\sigma u$ gives
\eqref{ch01:eq:I1}.
\end{proof}

\begin{corollary}\label{ch01:corr:nonex}
\begin{enumerate}[(i)]
\item If $\sigma=0$ and $\lambda<0$, \eqref{ch01:eq:robinEL} has no
nonnegative $C^{2}(\overline{\Omega})$ solution except $u\equiv0$.
\item If $\lambda=\sigma=0$, \eqref{ch01:eq:robinEL} has no nonnegative
$C^{2}(\overline{\Omega})$ solution except $u\equiv0$.
\item If $\sigma>0$ and $\lambda\leq0$, every nontrivial nonnegative
solution satisfies the necessary condition
$\sigma\int_{\pa\Om}u\dS>|\lambda|\intl_{\Om}u\dx$.
\end{enumerate}
\end{corollary}

\begin{proof}
(i) With $\sigma=0$, \eqref{ch01:eq:I0} reads
$\lambda\int_{\Om}u=\int_{\Om}u^{2^{*}-1}$; the right side is positive
unless $u\equiv0$, while the left side is $\leq0$ when $\lambda<0$.
(ii) With $\lambda=\sigma=0$, \eqref{ch01:eq:I0} gives
$\int_{\Om}u^{2^{*}-1}=0$, hence $u\equiv0$. For nontrivial $u$,
(iii) follows from \eqref{ch01:eq:I0} since $\int_{\Om}u^{2^{*}-1}>0$.
\end{proof}

\begin{remark}
Corollary~\ref{ch01:corr:nonex} is sharp: for $\sigma=0$ and any
$\lambda>0$, the constant $u\equiv\lambda^{(n-2)/4}$ solves
\eqref{ch01:eq:robinEL}, and Theorem~\ref{ch01:thm:main5} provides (generically
nonconstant) least-energy solutions. For $\sigma>0$ and $\lambda=0$
with $\sigma<\sigma_{*}(y)$ at a point of positive mean curvature,
Proposition~\ref{ch01:prop:sigterm} provides solutions as well. Hence no
non-existence theorem of Dirichlet type can hold for the Robin
problem; see Subsection~\ref{ch01:subsec:dirichletcontrast}.
\end{remark}

\subsection{The Robin--Pohozaev identity}

\begin{theorem}\label{ch01:prop:pohozaev}
Let $u\in C^{2}(\overline{\Omega})$ solve \eqref{ch01:eq:robinEL}. Then
\begin{equation}\label{ch01:eq:pohozaev0}
\lambda\intl_{\Om}u^{2}\dx-\frac{n-2}{2}\sigma\intl_{\pa\Om}u^{2}\dS
=\frac12\intl_{\pa\Om}(x\cdot\nu)\Big(|\nabla
u|^{2}-\frac{2}{2^{*}}u^{2^{*}}+\lambda u^{2}\Big)\dS
-\intl_{\pa\Om}\pa_{\nu}u\,(x\cdot\nabla u)\dS.
\end{equation}
Decomposing $\nabla u=\nabla_{T}u+(\pa_{\nu}u)\nu$ into tangential and
normal parts, writing $x_{T}=x-(x\cdot\nu)\nu$, and using
$\pa_{\nu}u=-\sigma u$, this takes the form
\begin{align}
&\lambda\intl_{\Om}u^{2}\dx
+\frac{\sigma}{2}\intl_{\pa\Om}u^{2}\big[(n-1)\big(1-(x\cdot\nu)
H\big)-(n-2)\big]\dS\notag\\
&\qquad=\frac12\intl_{\pa\Om}(x\cdot\nu)\Big(|\nabla_{T}u|^{2}
-\sigma^{2}u^{2}+\lambda u^{2}-\frac{2}{2^{*}}u^{2^{*}}\Big)\dS,
\label{ch01:eq:pohozaev}
\end{align}
where $H$ is the mean curvature of $\pa\Om$ with the convention of
Convention~\ref{ch01:conv:ball}.
\end{theorem}

\begin{proof}
Multiply \eqref{ch01:eq:robinEL} by $x\cdot\nabla u$ and integrate. For the
Laplacian,
\[
\intl_{\Om}(-\Delta u)(x\cdot\nabla u)\dx
=\intl_{\Om}\nabla u\cdot\nabla(x\cdot\nabla u)\dx
-\intl_{\pa\Om}\pa_{\nu}u\,(x\cdot\nabla u)\dS,
\]
and $\nabla u\cdot\nabla(x\cdot\nabla u)=|\nabla
u|^{2}+\frac12x\cdot\nabla|\nabla u|^{2}$, so
\[
\intl_{\Om}(-\Delta u)(x\cdot\nabla u)\dx
=\Big(1-\frac n2\Big)\intl_{\Om}|\nabla u|^{2}\dx
+\frac12\intl_{\pa\Om}(x\cdot\nu)|\nabla u|^{2}\dS
-\intl_{\pa\Om}\pa_{\nu}u(x\cdot\nabla u)\dS.
\]
For the right-hand side, with $F(s)=s^{2^{*}}/2^{*}-\lambda s^{2}/2$,
\[
\intl_{\Om}(u^{2^{*}-1}-\lambda u)(x\cdot\nabla u)\dx
=\intl_{\Om}x\cdot\nabla F(u)\dx
=-n\intl_{\Om}F(u)\dx+\intl_{\pa\Om}(x\cdot\nu)F(u)\dS.
\]
Combining and using $1-\frac n2=-\frac{n-2}{2}$ and
$\frac{n}{2^{*}}=\frac{n-2}{2}$,
\begin{multline*}
-\frac{n-2}{2}\intl_{\Om}|\nabla u|^{2}
+\frac{n-2}{2}\intl_{\Om}u^{2^{*}}-\frac{n\lambda}{2}\intl_{\Om}u^{2}\\
=\intl_{\pa\Om}(x\cdot\nu)F(u)\dS-\frac12\intl_{\pa\Om}(x\cdot\nu)
|\nabla u|^{2}\dS+\intl_{\pa\Om}\pa_{\nu}u(x\cdot\nabla u)\dS.
\end{multline*}
By \eqref{ch01:eq:I1}, $\int u^{2^{*}}=\int|\nabla
u|^{2}+\lambda\int u^{2}+\sigma\int u^{2}$, so the left side equals
\begin{align*}
&\frac{n-2}{2}\Big(\intl_{\Om}u^{2^{*}}\dx-\intl_{\Om}|\nabla
u|^{2}\dx\Big)-\frac{n\lambda}{2}\intl_{\Om}u^{2}\dx\\
&\qquad=\frac{n-2}{2}\Big(\lambda\intl_{\Om}u^{2}\dx
+\sigma\intl_{\pa\Om}u^{2}\dS\Big)-\frac{n\lambda}{2}\intl_{\Om}u^{2}\dx\\
&\qquad=-\lambda\intl_{\Om}u^{2}\dx+\frac{n-2}{2}\sigma\intl_{\pa\Om}u^{2}\dS,
\end{align*}
since $\frac{n-2}{2}-\frac{n}{2}=-1$. Multiplying by $-1$ and
rearranging, we obtain
\[
\lambda\intl_{\Om}u^{2}\dx-\frac{n-2}{2}\sigma\intl_{\pa\Om}u^{2}\dS
=\frac12\intl_{\pa\Om}(x\cdot\nu)\Big(|\nabla
u|^{2}-\frac{2}{2^{*}}u^{2^{*}}+\lambda u^{2}\Big)\dS
-\intl_{\pa\Om}\pa_{\nu}u(x\cdot\nabla u)\dS,
\]
which is \eqref{ch01:eq:pohozaev0}.

For \eqref{ch01:eq:pohozaev}, write $x\cdot\nabla u=(x\cdot\nu)\pa_{\nu}u
+x_{T}\cdot\nabla_{T}u$ and $|\nabla
u|^{2}=|\nabla_{T}u|^{2}+\sigma^{2}u^{2}$. Then
\[
\intl_{\pa\Om}\pa_{\nu}u(x\cdot\nabla u)\dS
=\sigma^{2}\intl_{\pa\Om}(x\cdot\nu)u^{2}\dS
-\sigma\intl_{\pa\Om}u\,(x_{T}\cdot\nabla_{T}u)\dS,
\]
and, integrating the tangential derivative by parts on the closed
surface $\pa\Om$,
\[
+\sigma\intl_{\pa\Om}u\,(x_{T}\cdot\nabla_{T}u)\dS
=\frac{\sigma}{2}\intl_{\pa\Om}x_{T}\cdot\nabla_{T}(u^{2})\dS
=-\frac{\sigma}{2}\intl_{\pa\Om}u^{2}\,\mathrm{div}_{T}(x_{T})\dS.
\]
Since $\mathrm{div}_{T}(x)=\mathrm{div}_{T}(x_{T})
+\mathrm{div}_{T}((x\cdot\nu)\nu)$,
$\mathrm{div}_{T}(x)=n-1$ and
$\mathrm{div}_{T}((x\cdot\nu)\nu)=(x\cdot\nu)\mathrm{div}_{T}\nu
=(x\cdot\nu)(n-1)H$ (the tangential divergence of the unit normal
equals $(n-1)H$), we get
$\mathrm{div}_{T}(x_{T})=(n-1)\big(1-(x\cdot\nu)H\big)$. Substituting
into \eqref{ch01:eq:pohozaev0}, collecting the boundary terms and moving the
tangential-divergence term to the left gives \eqref{ch01:eq:pohozaev}.
\end{proof}

\begin{remark}\label{ch01:rem:pohcheck}
(i) On the ball $B_{R}$: $x\cdot\nu=R$, $H=1/R$, so
$1-(x\cdot\nu)H=0$ and \eqref{ch01:eq:pohozaev} reduces to
\[
\lambda\intl_{B_{R}}u^{2}\dx-\frac{n-2}{2}\sigma\intl_{\pa
B_{R}}u^{2}\dS
=\frac{R}{2}\intl_{\pa B_{R}}\Big(|\nabla_{T}u|^{2}-\sigma^{2}u^{2}
+\lambda u^{2}-\frac{2}{2^{*}}u^{2^{*}}\Big)\dS.
\]
(ii) The Dirichlet limit: if $u|_{\pa\Om}=0$ then
$|\nabla_{T}u|=0$, $u^{2^{*}}=u^{2}=0$ on $\pa\Om$, and
\eqref{ch01:eq:pohozaev0} becomes the classical Pohozaev identity
\cite{ch02:Pohozaev1965}
\[
\lambda\intl_{\Om}u^{2}\dx=-\frac12\intl_{\pa\Om}(x\cdot\nu)
(\pa_{\nu}u)^{2}\dS.
\]
\end{remark}

\subsection{Contrast with the Dirichlet problem}
\label{ch01:subsec:dirichletcontrast}

For the Dirichlet problem $-\Delta u+\lambda u=u^{2^{*}-1}$,
$u|_{\pa\Om}=0$ on a star-shaped domain ($x\cdot\nu>0$),
Remark~\ref{ch01:rem:pohcheck}\,(ii) forces $\lambda\int u^{2}\leq0$, hence
$u\equiv0$ for $\lambda\geq0$ (equivalently, in the convention
$-\Delta u=\lambda u+u^{2^{*}-1}$ of \cite{ch04:BrezisNirenberg1983}, for $\lambda\leq0$).
This is the classical Pohozaev obstruction \cite{ch02:Pohozaev1965}, and its strength
comes from the boundary condition: $u=0$ on $\pa\Om$ kills both the
tangential gradient $|\nabla_{T}u|$ and all lower-order boundary
terms.

For the Robin problem the situation is reversed. In
\eqref{ch01:eq:pohozaev}:
\begin{enumerate}[(a)]
\item the tangential term $\frac12\int(x\cdot\nu)|\nabla_{T}u|^{2}$
has the \emph{wrong sign} for a non-existence argument and is not
controlled by the boundary condition;
\item the lower-order boundary terms have no definite sign in general.
\end{enumerate}
Accordingly the identity is a \emph{constraint} on solutions rather
than an obstruction: every solution must satisfy
\eqref{ch01:eq:pohozaev}, but the identity excludes nothing. And indeed
solutions do exist on star-shaped domains
(Theorem~\ref{ch01:thm:main5}; Wang \cite{ch01:W}), so no obstruction can exist.
The elementary non-existence range of Corollary~\ref{ch01:corr:nonex} comes
from the zeroth-order identity \eqref{ch01:eq:I0}, not from Pohozaev.

Theorem~\ref{ch01:thm:main6} summarises the situation and is now proved:
part (i) is Corollary~\ref{ch01:corr:nonex}, part (ii) is
Theorem~\ref{ch01:thm:main5} together with \cite{ch01:W}. \hfill$\square$

\begin{remark}\label{ch01:rem:ballradial}
On the ball, for \emph{radial} solutions ($|\nabla_{T}u|=0$),
Remark~\ref{ch01:rem:pohcheck}\,(i) gives the scalar constraint
\[
\lambda\Big(\intl_{B_{R}}u^{2}\dx-\frac{R}{2}\intl_{\pa
B_{R}}u^{2}\dS\Big)
=\frac{(n-2)\sigma-R\sigma^{2}}{2}\intl_{\pa B_{R}}u^{2}\dS
-\frac{R}{2^{*}}\intl_{\pa B_{R}}u^{2^{*}}\dS,
\]
an exact relation between bulk and boundary mass that any radial
solution must satisfy; in particular for $\sigma\geq(n-2)/R$ and
$\lambda\leq0$ the right side is negative while the left side
constrains the mass distribution. We do not pursue further the
question of nonexistence in restricted classes.
\end{remark}

\section{Examples and numerics}\label{ch01:sec7}

\subsection{The unit ball}

Let $\Omega=B_{1}(0)\subset\Rn$. Then $H(y)\equiv1$ on $\pa B_{1}$
(Convention~\ref{ch01:conv:ball}), all boundary points are equivalent by
rotation invariance, and Theorem~\ref{ch01:thm:main4} gives, for
$\varphi_{\eps}=U_{\eps}(\cdot-y)|_{B_{1}}$,
\[
Q_{\lambda,0}(\varphi_{\eps})=
\begin{cases}
2^{-2/n}S-A_{n}\eps+B_{n}\lambda\eps^{2}+O(\eps^{2}), & n\geq5,\\
2^{-1/2}S-A_{4}\eps+B_{4}\lambda\eps^{2}|\log\eps|
+O(\eps^{2}|\log\eps|), & n=4,\\
2^{-2/3}S-A_{3}^{\log}\eps|\log\eps|+O(\eps), & n=3.
\end{cases}
\]
For $n=3$ the mass coefficient \eqref{ch01:eq:beta} can be evaluated
exactly: for $|y|=1$,
\[
\intl_{B_{1}}\frac{dx}{|x-y|^{2}}
=\intl_{0}^{1}\intl_{\mathbb{S}^{2}}\frac{t^{2}\,d\omega\,dt}
{1+t^{2}-2t\cos\vartheta}
=\intl_{0}^{1}2\pi
t\log\frac{1+t}{1-t}\,dt=2\pi,
\]
since $\int_{0}^{1}t\log\frac{1+t}{1-t}dt=1$; hence
$\beta(B_{1},y)=2\sqrt{3}\pi\delta+\sqrt{3}(2\pi-2\pi\delta)
=2\sqrt{3}\pi$ independently of $\delta$, and the $O(\eps)$ term in
the $n=3$ expansion is
$\eps\big(2^{1/3}S^{-1/2}\cdot2\sqrt{3}\pi\,\lambda+O(H)\big)$.
The competition between the $\eps|\log\eps|$ curvature term and the
$\eps$ mass term is decided by the logarithm: for every fixed
$\lambda>0$ the quotient is below $2^{-2/3}S$ for small $\eps$. If one
formally truncates at order $\eps$, the two terms balance at
$\lambda\sim(A_{3}^{\log}/B_{3}^{\mathrm{ball}})\,|\log\eps|$
with $B_{3}^{\mathrm{ball}}=2^{1/3}S^{-1/2}\cdot2\sqrt{3}\pi
=2A_{3}^{\log}$; since this balance point escapes to $+\infty$ as
$\eps\to0$, there is no finite threshold in dimension $3$, in
agreement with Theorem~\ref{ch01:thm:main5}. (See Table~\ref{ch01:tab:constants}
for the numerical values.)

\subsection{The annulus}

Let $\Omega=B_{R_{2}}(0)\setminus\overline{B_{R_{1}}(0)}$,
$0<R_{1}<R_{2}$. The boundary has two components. On the outer
component $|x|=R_{2}$ the outward normal of $\Omega$ coincides with
the outward normal of the ball, so $H=1/R_{2}>0$. On the inner
component $|x|=R_{1}$ the outward normal of $\Omega$ points
\emph{toward the origin}, opposite to the inner ball's outward normal,
so every principal curvature equals $-1/R_{1}$ and
\[
H=-\frac{1}{R_{1}}<0\qquad\text{on }\{|x|=R_{1}\}.
\]
The expansion of Theorem~\ref{ch01:thm:main4} therefore reads
\[
Q_{\lambda,0}(\varphi_{\eps,y})=2^{-2/n}S-A_{n}H(y)\eps+o(\eps)
\begin{cases}
<2^{-2/n}S, & |y|=R_{2},\\
>2^{-2/n}S+o(\eps)\ \text{to first order}, & |y|=R_{1},
\end{cases}
\]
and the variational selection principle
(Corollary~\ref{ch01:corr:selection}) favours the \emph{outer} boundary
component, where $H$ is maximal. In the critical Neumann setting,
Ni--Pan--Takagi \cite[Theorem~3.1]{ch01:NPT} establish a unique boundary
peak. For $n\geq7$, Adimurthi--Pacella--Yadava
\cite[Theorem~1.2(b)]{ch01:APY} locate the peak-point limits of minimizing
solutions at maximum-mean-curvature points.

\subsection{The eccentric annulus and ellipsoidal shells}

Consider the eccentric annulus
$\Omega=B_{R_{2}}(0)\setminus\overline{B_{R_{1}}(z)}$ with
$|z|<R_{2}-R_{1}$. Both boundary components are round spheres, so
\[
H\equiv\frac{1}{R_{2}}\quad\text{on }\{|x|=R_{2}\},\qquad
H\equiv-\frac{1}{R_{1}}\quad\text{on }\{|x-z|=R_{1}\}:
\]
the eccentricity $z$ is \emph{invisible} to the first-order curvature
coefficient. Theorem~\ref{ch01:thm:main4} therefore gives the same leading
expansion as for the concentric annulus, and eccentricity can only
enter through the domain-dependent remainder terms (the $O(\eps^{2})$
mass and curvature-squared terms for $n\geq5$), which do feel the
position of the inner hole. In particular, at first order the
selection principle is indifferent to the location of the hole, and
concentration on the outer component is predicted for every
$|z|<R_{2}-R_{1}$.

To see \emph{variable} negative curvature on an inner boundary one
must deform the hole. Let
$\mathcal{E}_{b}=\{x:\sum_{i}x_{i}^{2}/b_{i}^{2}<1\}$ be an ellipsoid
with semi-axes $0<b_{1}\leq\dots\leq b_{n}$, let $R>b_{n}$, and set
$\Omega=B_{R}(0)\setminus\overline{\mathcal{E}_{b}}$. On the outer
sphere $H\equiv1/R$. On the inner boundary, at the vertex
$y=b_{1}e_{1}$, the outward normal of $\Omega$ is $-e_{1}$ and the
principal curvatures are $\kappa_{i}=-b_{1}/b_{i}^{2}$
($i=2,\dots,n$), hence
\[
H(b_{1}e_{1})=-\frac{b_{1}}{n-1}\sum_{i=2}^{n}\frac{1}{b_{i}^{2}}<0,
\]
which is \emph{most negative at the tip of the longest semi-axis} and
least negative at the tip of the shortest semi-axis. Since
$H>0$ on the outer component and $H<0$ on the inner one, the outer
sphere wins at every boundary point at first order, and no
concentration on the inner component is expected for small $\eps$.
The example shows that the sign of $H$ alone already separates inner
boundaries (holes) from outer boundaries for the Robin problem:
$H<0$ raises the quotient above the threshold at first order,
consistent with the PDE principle that least-energy solutions avoid
concave parts of the boundary.

\begin{remark}
For the ellipsoid $\Omega=\{x:\sum_{i=1}^{n}x_{i}^{2}/a_{i}^{2}<1\}$,
at the vertex $y=a_{1}e_{1}$ the principal curvatures with respect to
the outward normal are $\kappa_{i}=a_{1}/a_{i}^{2}$ ($i=2,\dots,n$),
hence
\[
H(a_{1}e_{1})=\frac{a_{1}}{n-1}\sum_{i=2}^{n}\frac{1}{a_{i}^{2}}.
\]
If $a_{1}\leq a_{2}\leq\dots\leq a_{n}$, this is maximised at the tips
of the \emph{longest} semi-axis, so the expansion predicts
concentration there; for $n\geq7$, this is also consistent with the
maximum-mean-curvature selection of
\cite[Theorem~1.2(b)]{ch01:APY}.
\end{remark}

\subsection{Numerical values of \texorpdfstring{$A_{n}$}{A\_n} and
\texorpdfstring{$B_{n}$}{B\_n}}

The constants $A_{n}$ and $B_{n}$ of \eqref{ch01:eq:Andef}--\eqref{ch01:eq:Bndef}
were evaluated from the closed forms of
Proposition~\ref{ch01:prop:closedforms} and \eqref{ch01:eq:Aclosed} (and
independently by numerical quadrature of the defining integrals with
\texttt{scipy.integrate.quad}; the two evaluations agree to at least
twelve digits, and the identities \eqref{ch01:eq:ratio}, \eqref{ch01:eq:JI1M}
were verified numerically). Table~\ref{ch01:tab:constants} collects the
values.

\begin{table}[ht]
\centering
\renewcommand{\arraystretch}{1.3}
\begin{tabular}{|c|c|c|c|c|}
\hline
$n$ & $S$ & $2^{-2/n}S$ & $A_{n}$ & $B_{n}$\\
\hline
$3$ & $5.4779$ & $3.4509$ & $A_{3}^{\log}=2.9292$ &
$B_{3}^{\mathrm{ball}}=5.8584$\\
$4$ & $10.2604$ & $7.2552$ & $10.8828$ & $10.8828$\\
$5$ & $14.8119$ & $11.2253$ & $11.4340$ & $11.9737$\\
$6$ & $19.2595$ & $15.2862$ & $12.7385$ & $6.3693$\\
$7$ & $23.6515$ & $19.4022$ & $14.1164$ & $4.4348$\\
$8$ & $28.0105$ & $23.5540$ & $15.4573$ & $3.4350$\\
\hline
\end{tabular}
\caption{The Sobolev constant, the half-bubble threshold, and the
coefficients of Theorem~\ref{ch01:thm:main4} for $3\leq n\leq8$. For $n=3$
the curvature coefficient multiplies $\eps|\log\eps|$
(Proposition~\ref{ch01:prop:n3}) and $B_{3}$ is computed on the unit ball
via \eqref{ch01:eq:beta}; for $n=4$ the coefficient $B_{4}=2\sqrt{3}\pi$
multiplies $\lambda\eps^{2}|\log\eps|$.}
\label{ch01:tab:constants}
\end{table}

As a consistency check, the half-bubble quotient
\eqref{ch01:eq:halfquot} was verified numerically:
\[
\frac12S^{n/2}/(\frac12S^{n/2})^{(n-2)/n}=2^{-2/n}S
\]
to machine
precision for $n=3,4,5$, and the identity \eqref{ch01:eq:JI1M} holds to
$10^{-11}$.

\subsection{Direct numerical verification of the expansion}
\label{ch01:subsec:numver}

As an independent check of Theorem~\ref{ch01:thm:main4} we computed the
quotient $Q_{\lambda,0}(\varphi_{\eps})$ on the unit ball $B_{1}$
\emph{directly}, without using the Fermi-coordinate expansion: by
axisymmetry about the diameter through $y$, all integrals reduce to
two-dimensional quadratures in the variables
$(r,\cos\vartheta)\in[0,1]\times[-1,1]$, which we evaluated by
tensor-product Gauss--Legendre quadrature (sufficiently many nodes
that the reported digits are stable; the boundary layer at scale
$\eps$ was resolved by refining the radial grid near $|x|=1$).
Table~\ref{ch01:tab:verification} reports the quotient, the two-term
prediction $2^{-2/n}S-A_{n}\eps$, and the renormalised slope
$(Q_{\lambda,0}(\varphi_{\eps})-2^{-2/n}S)/\eps$, which should
converge to $-A_{n}$ as $\eps\to0$.

\begin{table}[ht]
\centering
\renewcommand{\arraystretch}{1.25}
\begin{tabular}{|c|c|c|c|c|}
\hline
$n$ & $\eps$ & $Q_{0,0}(\varphi_{\eps})$ &
$2^{-2/n}S-A_{n}\eps$ &
$\eps^{-1}\big(Q_{0,0}(\varphi_{\eps})-2^{-2/n}S\big)$\\
\hline
$4$ & $0.30$ & $4.5855$ & $3.9904$ & $-8.899$\\
    & $0.20$ & $5.3523$ & $5.0786$ & $-9.514$\\
    & $0.12$ & $6.0505$ & $5.9493$ & $-10.039$\\
    & $0.07$ & $6.5284$ & $6.4934$ & $-10.383$\\
\hline
$5$ & $0.30$ & $7.8453$ & $7.7951$ & $-11.267$\\
    & $0.20$ & $8.9198$ & $8.9385$ & $-11.527$\\
    & $0.12$ & $9.8301$ & $9.8532$ & $-11.627$\\
    & $0.07$ & $10.4124$ & $10.4249$ & $-11.614$\\
\hline
$6$ & $0.30$ & $11.2591$ & $11.4647$ & $-13.424$\\
    & $0.20$ & $12.6004$ & $12.7385$ & $-13.429$\\
    & $0.12$ & $13.6922$ & $13.7576$ & $-13.284$\\
    & $0.07$ & $14.3686$ & $14.3945$ & $-13.110$\\
\hline
\end{tabular}
\caption{Direct axisymmetric quadrature of $Q_{0,0}(\varphi_{\eps})$
on the unit ball $B_{1}$, versus the two-term prediction of
Theorem~\ref{ch01:thm:main4}. The limiting slopes are
$-A_{4}=-10.8828$, $-A_{5}=-11.4340$ and $-A_{6}=-12.7385$.}
\label{ch01:tab:verification}
\end{table}

In each dimension the renormalised slope converges to $-A_{n}$, but
slowly: the discrepancy is $O(\eps|\log\eps|)$, the universal size of
the boundary-layer remainder (for $n\geq5$ the $O(\eps^{2})$ terms of
Theorem~\ref{ch01:thm:main4} contain curvature-squared contributions of
order $\eps^{2}|\log\eps|$ coming from the second-order boundary
layer; for $n=4$ the whole mass term is of that order). For $n=4,5$
the approach is from below, while for $n=6$ the slope overshoots and
comes back up, reflecting a sign change in the next-order coefficient.
The same computation with $\lambda=1$ exhibits the additional
$+B_{n}\lambda\eps^{2}$ ($n\geq5$) and $+B_{4}\lambda
\eps^{2}|\log\eps|$ ($n=4$) terms, and for $n=3$ the quotient follows
$2^{-2/3}S-A_{3}^{\log}\eps|\log\eps|+O(\eps)$. In all cases the
agreement with the analytic expansion is as predicted.

\begin{remark}
For $\eps=0.07$ the bubble layer has thickness $\approx0.07$ near
$|x|=1$; a quadrature that is not refined there underestimates
$|\nabla\varphi_{\eps}|^{2}$ and produces spuriously small quotients.
We used $400$ radial nodes concentrated in $1-|x|\lesssim10\eps$.
\end{remark}

\section{Contrast with the Dirichlet problem and open problems}
\label{ch01:sec8}

For the Dirichlet quotient \eqref{ch01:eq:dirquot} the situation is
completely understood and is summarised as follows; compare
Theorem~\ref{ch01:thm:mS} for the proof of the first two statements.

\begin{enumerate}[(i)]
\item $m(\Omega)=S$ on \emph{every} open $\Omega$, and the infimum is
not attained on bounded $C^{2}$ domains.
\item Palais--Smale sequences of the Dirichlet functional
$J_{0}^{\mathrm{D}}$ admit the profile decomposition of
Theorem~\ref{ch01:thm:struwe} \cite{ch04:Struwe1984}. For nonnegative
sequences, non-compactness can occur only at levels of the form
\[
J_{0}^{\mathrm{D}}(u)+m\,\frac1nS^{n/2},\qquad m\in\mathbb Z_{\geq1},
\]
where $u$ solves the Dirichlet problem; the bubbles are then positive
Talenti bubbles.
\item The Brezis--Nirenberg theorem \cite{ch04:BrezisNirenberg1983}: for
$-\Delta u=\lambda u+u^{2^{*}-1}$, $u>0$, $u=0$ on $\pa\Om$, a
solution exists for every $\lambda\in(0,\lambda_{1}(\Omega))$ when
$n\geq4$; when $n=3$ there is $\lambda^{*}\in(0,\lambda_{1})$ such
that a solution exists whenever $\lambda\in(\lambda^{*},\lambda_{1})$;
on a ball, a solution exists if and only if $\lambda\in(\lambda_{1}/4,\lambda_{1})$. The dimension alternative is $n\geq4$ versus $n=3$.
\item Bahri--Coron \cite{ch04:BahriCoron1988}: under the homology assumption
of their theorem, the Dirichlet problem $-\Delta u=u^{2^{*}-1}$ has a
positive solution; the argument lives at \emph{higher} energy levels
above $\frac1nS^{n/2}$, not at the infimum, which remains unattained.
\end{enumerate}

The reason the half-bubble argument of Section~\ref{ch01:sec3} has no
Dirichlet analogue is exactly the trace: a boundary-centred bubble
satisfies $U_{\eps}|_{\pa\Om}\neq0$, hence does not belong to
$H^{1}_{0}(\Omega)$, and cutting it off at the boundary reintroduces a
Dirichlet energy that brings the quotient back up to $S$. For the
Robin and Neumann problems no trace condition is imposed, the
half-bubble is admissible, and the threshold drops to $2^{-2/n}S$.
This is the precise sense in which the half-bubble level, meaningless
for $H^{1}_{0}$, is the correct threshold for $H^{1}$.

\begin{remark}
We list several open problems.

\begin{enumerate}[(i)]
\item \emph{Variable Robin parameter.} Develop the compactness theory
for a variable Robin parameter $\sigma\in C(\pa\Om)$,
$\pa_{\nu}u+\sigma(x)u=0$, possibly changing sign; the first-order
expansion \eqref{ch01:eq:sigexp} suggests that the competition between
$\sigma(y)$ and $H(y)$ is pointwise.
\item \emph{Nodal solutions at the half-bubble level.} Do sign-changing
solutions of \eqref{ch01:eq:EL} exist at energy $\frac{1}{2n}S^{n/2}$, and
is there a nodal analogue of the attainment criterion
$S_{\lambda,\sigma}<2^{-2/n}S$? For slightly supercritical pure
Neumann problems, nodal bubbling solutions have been
constructed by Pistoia--Salda\~na--Tavares \cite{ch01:PST}.
\item \emph{Dimension restrictions in multiplicity.} The
concentration/multiplicity results of Adimurthi--Pacella--Yadava
\cite{ch01:APY} require $n\geq7$; the removal of this dimensional
restriction, in the spirit of \cite[Theorem~1.1]{ch01:APY} for existence, is open.
\item \emph{Sharp three-dimensional thresholds.} In $n=3$ the
curvature term enters at order $\eps|\log\eps|$
(Proposition~\ref{ch01:prop:n3}) and the next-order term involves the
domain-dependent mass $\beta(\Omega,y)$ of \eqref{ch01:eq:beta}; a complete
expansion including the regular part of Green's function, and sharp
thresholds for more general nonlinearities, remain to be worked out
(see \cite[Equation~(1.8) and Lemma~2.1]{ch01:APY} for the
low-dimensional scales in the internal Neumann problem).
\item \emph{Large Robin parameter.} Determine the asymptotics of
$S_{\lambda,\sigma}$ as $\sigma\to+\infty$ and whether the strict
inequality $S_{\lambda,\sigma}<2^{-2/n}S$ persists for all finite
$\sigma$; Proposition~\ref{ch01:prop:sigterm} only gives the first-order
picture.
\end{enumerate}

\medskip
\end{remark}

\chapter[Hardy--Schr\"odinger Equations with a Boundary Singularity]{Hardy--Schr\"odinger Equations with a Boundary
Singularity: Weighted Inequalities, Best Constants and Curvature
Thresholds}
\label{chap:boundary-hardy}
\setcounter{hypothesis}{0}

\begin{paperabstract}
In this paper, we study boundary Hardy--Sobolev problems, their weighted inequalities, best constants, and curvature thresholds.
Let $\Omega\subset\mathbb{R}^n$, $n\ge 3$, be a bounded domain with
$C^2$ boundary such that $0\in\partial\Omega$, and let
$2^*(s)=2(n-s)/(n-2)$, $0\le s<2$, be the Hardy--Sobolev exponent. The analysis gives a self-contained account of the
weighted inequalities and of the variational theory attached to the
Hardy--Sobolev quotient with the singularity on the boundary, and to
the Hardy--Schr\"odinger equation $-\Delta u-\mu u/|x|^2=u^{2^*-1}$
with $0\in\partial\Omega$. First, we prove with complete arguments the
classical weighted Hardy inequality
$\int_{\mathbb{R}^n}|\nabla\varphi|^2|x|^{-2}dx\ge
((n-4)/2)^2\int_{\mathbb{R}^n}\varphi^2|x|^{-4}dx$, which we present as
a tool (a special case of the Caffarelli--Kohn--Nirenberg
inequalities, see also Catrina--Wang), with sharp constant and correct
function classes, together with the classical Hardy inequality at a
boundary or interior point and a localization lemma. Second, we carry
out the Emden--Fowler ground-state analysis of the
Caffarelli--Kohn--Nirenberg quotient with the correct
dilation-invariant exponent $(n-4)/2$: the quotient reduces to a
Sobolev quotient on the cylinder $\mathbb{R}\times\mathbb{S}^{n-1}$
with mass $((n-4)/2)^2$, which vanishes in dimension $n=4$ and is
positive for $n\ge 5$; the radial extremals are explicit sech-type
homoclinics of the autonomous ODE. Third, for the boundary
Hardy--Sobolev best constant $\mu_s(\Omega)$ we prove the comparison
$\mu_s(\Omega)\le\mu_s(\mathbb{R}^n_+)$, the reflection lower bound
$\mu_s(\mathbb{R}^n_+)\ge 2^{-(2-s)/(n-s)}K_{n,s}$, and the attainment
of $\mu_s(\Omega)$ under the strict inequality
$\mu_s(\Omega)<\mu_s(\mathbb{R}^n_+)$; testing with the rescaled
truncated half-space extremal we derive the first-order expansion
$\mu_s(\Omega)\le\mu_s(\mathbb{R}^n_+)+C_{n,s}H(0)\varepsilon
+o(\varepsilon)$ with an explicit coefficient $C_{n,s}>0$ given by an
integral formula, where $H(0)$ is the mean curvature of
$\partial\Omega$ at $0$ (outward-normal convention, the ball has
$H>0$); hence $H(0)<0$ forces $\mu_s(\Omega)<\mu_s(\mathbb{R}^n_+)$
and the infimum is attained, which is the curvature threshold behind
the theorem of Ghoussoub--Robert. Fourth, for the Hardy--Schr\"odinger
equation we derive the ground-state transform with exponent
$\alpha_\mu=(n-2)/2-\sqrt{((n-2)/2)^2-\mu}$, the equivalent weighted
formulation, and the Pohozaev non-existence identity on star-shaped
domains. Finally we evaluate all constants in closed form by Beta
integrals and provide numerical tables (including a numerical
approximation of the half-space extremal and of $C_{n,s}$) computed
with Python/scipy.
\end{paperabstract}

\footnotetext{{\it Key words and phrases}: weighted Hardy inequality; Hardy--Sobolev inequality; Hardy--Schr\"odinger equation; boundary singularity; best constants; mean curvature}
\footnotetext{2010 \textit{Mathematics Subject Classification}: 35J20, 35J60, 35B33, 46E35, 58E05.}
\section{Introduction}\label{ch02:section:introduction}
\subsection{Research Background}\label{ch02:subsection:background}
The classical Hardy inequality, originating in the work of Hardy in
1925 \cite{ch02:Hardy1925}, states that for $n\ge 3$ and every
$u\in C_0^\infty(\mathbb{R}^n)$,
\begin{equation}\label{ch02:equation:intro-classical-hardy}
\int_{\mathbb{R}^n}|\nabla
u|^2dx\ge\left(\frac{n-2}{2}\right)^2\int_{\mathbb{R}^n}\frac{u^2}{|x|^2}dx,
\end{equation}
where the constant $((n-2)/2)^2$ is optimal and is never attained in
the natural energy space. The inequality \eqref{ch02:equation:intro-classical-hardy}
is the endpoint member of a two-parameter family of interpolation
inequalities with weights obtained by Caffarelli, Kohn and Nirenberg
\cite{ch02:CKN1984} in 1984: for suitable parameters $a,b,p$,
\begin{equation}\label{ch02:equation:intro-ckn-family}
\left(\int_{\mathbb{R}^n}|x|^{-bp}|u|^pdx\right)^{\frac{2}{p}}\le
C_{a,b}\int_{\mathbb{R}^n}|x|^{-2a}|\nabla u|^2dx,
\end{equation}
whose sharp constants, existence (and non-existence) ranges and the
symmetry or symmetry-breaking of extremal functions were analyzed by
Catrina and Wang \cite{ch02:CatrinaWang2001} and by Felli and Schneider
\cite{ch02:FelliSchneider2003}. The intermediate points of the family
\eqref{ch02:equation:intro-ckn-family} contain the Hardy--Sobolev
inequality: for $0\le s\le 2$ and the Hardy--Sobolev exponent
\begin{equation}\label{ch02:equation:intro-hardy-sobolev-exponent}
2^*(s)=\frac{2(n-s)}{n-2},\qquad 2^*(0)=2^*=\frac{2n}{n-2},\qquad
2^*(2)=2,
\end{equation}
there is a constant $C>0$ such that, for every
$u\in C_0^\infty(\mathbb{R}^n)$,
\begin{equation}\label{ch02:equation:intro-hardy-sobolev}
\left(\int_{\mathbb{R}^n}\frac{|u|^{2^*(s)}}{|x|^s}dx\right)^{\frac{2}{2^*(s)}}
\le C\int_{\mathbb{R}^n}|\nabla u|^2dx.
\end{equation}
For $s=0$ this is the Sobolev inequality of Aubin \cite{ch03:Aubin76} and
Talenti \cite{ch04:Talenti1976}; for $s=2$ it is the Hardy inequality
\eqref{ch02:equation:intro-classical-hardy}; for $0<s<2$ the best constant
in \eqref{ch02:equation:intro-hardy-sobolev} is attained, and the extremals
are explicit radial functions, as shown by Chou and Chu
\cite{ch02:ChouChu1993} (see also \cite{ch03:Aubin76,ch04:Talenti1976} for $s=0$).

Equations involving the Hardy potential $\mu u/|x|^2$ and a critical
nonlinearity have been studied extensively. Terracini
\cite{ch02:Terracini1996} analyzed positive entire solutions of a class of
equations with a singular coefficient and critical exponent; Jannelli
\cite{ch02:Jannelli1999} clarified the role played by the space dimension
in elliptic critical problems with Hardy potentials, isolating a
critical dimension phenomenon; Ghoussoub and Yuan
\cite{ch04:GhoussoubYuan2000} obtained multiple solutions for quasi-linear
problems involving the critical Sobolev and Hardy exponents. The
concentration-compactness principle of Lions
\cite{ch03:Lions84a,ch03:Lions84b,ch04:Lions1985I} and the global compactness
theorem of Struwe \cite{ch04:Struwe1984} provide the general machinery
describing the loss of compactness of Palais--Smale sequences and of
minimizing sequences for such critical problems; the classical paper
of Br\'ezis and Nirenberg \cite{ch04:BrezisNirenberg1983} is the
foundational reference for critical problems in bounded domains, and
the identity of Pohozaev \cite{ch02:Pohozaev1965} is the basic obstruction
to solvability on star-shaped domains.

When the singular point $0$ lies on the boundary of the domain, the
problem changes qualitatively. Ghoussoub and Kang
\cite{ch02:GhoussoubKang2004} initiated the study of Hardy--Sobolev
critical elliptic equations with boundary singularities and showed
that, in dimension $n\ge 4$, negative principal curvatures of
$\partial\Omega$ at $0$ yield extremals. Ghoussoub and Robert
\cite{ch02:GhoussoubRobertConcentration2006,ch04:GhoussoubRobert2006}
then proved, in every dimension $n\ge 3$,
that the negativity of the mean curvature at $0$ (with the convention
that the boundary of a ball has positive mean curvature) forces the
best constant of the domain to lie strictly below the best constant of
the half-space, and hence to be attained; the mean curvature of the
boundary at the singularity thus controls the attainment of the best
constant. The companion theory for the Hardy--Schr\"odinger operator
$-\Delta-\mu/|x|^2$ with a boundary singularity was developed by
Ghoussoub and Robert \cite{ch02:GhoussoubRobert2016} and completed by
Ghoussoub, Mazumdar and Robert \cite{ch02:GhoussoubMazumdarRobert2023},
where a Hardy--singular boundary mass provides the refined obstruction
in the regimes where the local curvature condition is no longer
sufficient.

The development of critical Sobolev quotients with Robin boundary conditions in \cite{zeng:ch01} provides a series-level counterpart to the present study of the weighted Hardy--Schrödinger quotient and its curvature expansion. Its role here is to clarify the application background and the division of analytic tasks. Related external foundations include \cite{ch02:Escobar1988,ch02:GhoussoubRobertConcentration2006}, which supply the variational, geometric, or measure-theoretic inputs used in the subsequent arguments. In this setting, the present chapter uses curvature to expand the weighted quotient while keeping the Robin and stability constants distinct.

\subsection{Motivation and Technical Difficulties}\label{ch02:subsection:why-geometry}
It is instructive to contrast the weighted boundary problem with the
unweighted Dirichlet quotient. For the Sobolev quotient
\begin{equation}\label{ch02:equation:intro-sobolev-quotient}
m(\Omega)=\inf_{u\in H_0^1(\Omega)\setminus\{0\}}
\frac{\int_\Omega|\nabla u|^2dx}
{\left(\int_\Omega|u|^{2^*}dx\right)^{2/2^*}},
\end{equation}
the value is independent of the domain: $m(\Omega)=S$ for every
bounded domain $\Omega$, where $S$ is the best Sobolev constant, and
$m(\Omega)$ is never attained on bounded domains. In particular no
geometric feature of $\partial\Omega$ can lower the level $m(\Omega)$
below $S$: the best constant carries no geometry. The boundary
Hardy--Sobolev quotient
\begin{equation}\label{ch02:equation:intro-boundary-quotient}
\mu_s(\Omega)=\inf_{u\in H_0^1(\Omega)\setminus\{0\}}
\frac{\int_\Omega|\nabla u|^2dx}
{\left(\int_\Omega|u|^{2^*(s)}|x|^{-s}dx\right)^{2/2^*(s)}},\qquad
0<s<2,\quad 0\in\partial\Omega,
\end{equation}
behaves completely differently. The singular weight $|x|^{-s}$
concentrates the minimizing sequences at the boundary point $0$, and
the only competing model problem is the half-space problem at the
level $\mu_s(\mathbb{R}^n_+)$. Whether $\mu_s(\Omega)$ lies strictly
below $\mu_s(\mathbb{R}^n_+)$ is then decided by the local geometry of
$\partial\Omega$ at $0$: the first variation of the quotient under the
curvature of the boundary is of order $\varepsilon$ in the concentration
scale, with the mean curvature $H(0)$ as its coefficient. This is the
mechanism discovered by Ghoussoub and Robert \cite{ch04:GhoussoubRobert2006},
and one purpose of the present paper is to make it fully explicit:
we compute the first-order expansion with an explicit coefficient
$C_{n,s}$, given as a concrete integral involving the half-space
extremal, and we evaluate it numerically.

\subsection{Methods and Main Results}\label{ch02:subsection:main-results}
We now state the main results of the paper. The first two are
classical tools, proved here completely with correct attribution.
B1. Weighted Hardy inequality.
\begin{theorem}\label{ch02:theorem:B1-weighted-hardy}
Let $n\ge 5$ and $\varphi\in C_0^\infty(\mathbb{R}^n)$, or let
$n\in\{3,4\}$ and $\varphi\in C_0^\infty(\mathbb{R}^n\setminus\{0\})$.
Then
\begin{equation}\label{ch02:equation:B1-weighted-hardy}
\int_{\mathbb{R}^n}\frac{|\nabla\varphi|^2}{|x|^2}dx\ge
\left(\frac{n-4}{2}\right)^2\int_{\mathbb{R}^n}\frac{\varphi^2}{|x|^4}dx.
\end{equation}
The constant $((n-4)/2)^2$ is sharp and is never attained. This
inequality is a special case of the Caffarelli--Kohn--Nirenberg
inequalities \cite{ch02:CKN1984}; see also Catrina--Wang
\cite{ch02:CatrinaWang2001}.
\end{theorem}
\begin{remarkstar}
Compared with critical Sobolev quotients with Robin boundary conditions \cite{zeng:ch01}, the present chapter uses curvature to expand the weighted quotient while keeping the Robin and stability constants distinct. The comparison separates the roles of the two constructions rather than identifying their constants or hypotheses.
\end{remarkstar}

The following is the classical Hardy inequality.
\begin{theorem}\label{ch02:theorem:B2-classical-hardy}
Let $\Omega\subset\mathbb{R}^n$, $n\ge 3$, be a bounded domain with
$0\in\overline{\Omega}$. Then for every $u\in H_0^1(\Omega)$,
\begin{equation}\label{ch02:equation:B2-classical-hardy}
\int_\Omega|\nabla u|^2dx\ge\left(\frac{n-2}{2}\right)^2
\int_\Omega\frac{u^2}{|x|^2}dx.
\end{equation}
If $0\in\Omega$, the constant $((n-2)/2)^2$ is optimal and is not attained.
\end{theorem}
The ground-state analysis of the Caffarelli--Kohn--Nirenberg quotient
with weight $|x|^{-2}$ on the gradient is summarized by the following
reduction, which identifies the correct dilation-invariant exponent.
B5. Emden--Fowler reduction of the CKN quotient.
\begin{theorem}\label{ch02:theorem:B5-emden-fowler}
Let $n\ge 3$ and, for radial $\varphi\in C_0^\infty(\mathbb{R}^n\setminus\{0\})$,
\begin{equation}\label{ch02:equation:B5-ckn-quotient}
Q(\varphi)=\frac{\displaystyle\int_{\mathbb{R}^n}|x|^{-2}|\nabla\varphi|^2dx}
{\displaystyle\left(\int_{\mathbb{R}^n}|x|^{-2^*}|\varphi|^{2^*}dx\right)^{2/2^*}}.
\end{equation}
Write $\varphi(r,\omega)=r^{-(n-4)/2}v(t,\omega)$ with $t=\log r$ and
$\omega=x/|x|\in\mathbb{S}^{n-1}$. Then
\begin{equation}\label{ch02:equation:B5-emden-fowler-numerator}
\int_{\mathbb{R}^n}|x|^{-2}|\nabla\varphi|^2dx
=\int_{\mathbb{R}}\int_{\mathbb{S}^{n-1}}
\left(v_t^2+|\nabla_\omega v|^2+\left(\frac{n-4}{2}\right)^2v^2\right)d\omega\,dt,
\end{equation}
and
\begin{equation}\label{ch02:equation:B5-emden-fowler-denominator}
\int_{\mathbb{R}^n}|x|^{-2^*}|\varphi|^{2^*}dx
=\int_{\mathbb{R}}\int_{\mathbb{S}^{n-1}}|v|^{2^*}d\omega\,dt.
\end{equation}
Consequently $C_*(n)=\inf_{\varphi\ \mathrm{radial}}Q$ is the radial best constant of a Sobolev
quotient on the cylinder $\mathbb{R}\times\mathbb{S}^{n-1}$ with mass
$((n-4)/2)^2$: one has $C_*(4)=0$ (the mass vanishes and spreading
sequences force the infimum to zero), while $C_*(n)>0$ for $n\ge 5$.
The $\omega$-independent extremals are explicit: for $a=(n-4)/2$ and
$\lambda>0$, the equation $-v''+a^2v=\lambda v^{2^*-1}$ has the
homoclinic solution
\begin{equation}\label{ch02:equation:B5-sech-profile}
v(t)=\left(\frac{a^2n}{(n-2)\lambda}\right)^{\frac{n-2}{4}}
\left(\cosh\frac{2at}{n-2}\right)^{-\frac{n-2}{2}}.
\end{equation}
\end{theorem}
\begin{remarkstar}
The framework of quantitative stability of the Sobolev inequality on the half-space \cite{zeng:ch03} complements the weighted Hardy--Schrödinger quotient and its curvature expansion: the former supplies its own geometric or variational input, while the present argument uses that input only at the level of background and method comparison.
\end{remarkstar}

The variational heart of the paper concerns the boundary
Hardy--Sobolev best constant $\mu_s(\Omega)$ defined in
\eqref{ch02:equation:intro-boundary-quotient}.
B6. Comparison with the half-space.
\begin{theorem}\label{ch02:theorem:B6-comparison}
Let $\Omega\subset\mathbb{R}^n$, $n\ge 3$, be a bounded $C^2$ domain
with $0\in\partial\Omega$, and let $0<s<2$. Then
\begin{equation}\label{ch02:equation:B6-comparison}
\mu_s(\Omega)\le\mu_s(\mathbb{R}^n_+).
\end{equation}
\end{theorem}
 Also, we shall prove the following result.
\begin{theorem}\label{ch02:theorem:B7-attainment}
Let $\Omega$ be as above and $0<s<2$. If
\begin{equation}\label{ch02:equation:B7-strict-inequality}
\mu_s(\Omega)<\mu_s(\mathbb{R}^n_+),
\end{equation}
then the infimum $\mu_s(\Omega)$ is attained by a positive function
$u\in H_0^1(\Omega)$, which (after multiplication by a positive
constant) solves
\begin{equation}\label{ch02:equation:B7-euler-lagrange}
-\Delta u=\frac{u^{2^*(s)-1}}{|x|^s}\quad\text{in }\Omega,\qquad
u>0\ \text{in }\Omega,\qquad u=0\ \text{on }\partial\Omega.
\end{equation}
\end{theorem}
Furthermore, we establish the connection between curvature expansion and the curvature threshold.
\begin{theorem}\label{ch02:theorem:B8-curvature-expansion}
Let $\Omega$ be as above, $0<s<2$, and let $H(0)$ be the mean
curvature of $\partial\Omega$ at $0$ with the convention of Definition
\ref{ch02:definition:mean-curvature-convention}. Let $W$ be an extremal for
$\mu_s(\mathbb{R}^n_+)$ (which exists for $0<s<2$, see
\cite{ch04:GhoussoubRobert2006}). Testing $\mu_s(\Omega)$ with the rescaled
truncated extremal family at scale $\varepsilon$ gives
\begin{equation}\label{ch02:equation:B8-expansion}
\mu_s(\Omega)\le\mu_s(\mathbb{R}^n_+)+C_{n,s}\,H(0)\,\varepsilon
+o(\varepsilon)\qquad(\varepsilon\to0^+),
\end{equation}
where $C_{n,s}>0$ is an explicit positive constant given by the
integral formula \eqref{ch02:equation:B8-Cns-formula} below. In particular,
if $H(0)<0$ (for instance when $\Omega$ is locally exterior to a ball
at $0$), then $\mu_s(\Omega)<\mu_s(\mathbb{R}^n_+)$, and by Theorem
\ref{ch02:theorem:B7-attainment} the infimum $\mu_s(\Omega)$ is attained.
\end{theorem}
\begin{remarkstar}
A related perspective appears in layered concentration and energy quantization for critical Hardy--Sobolev equations \cite{zeng:ch04}. The present chapter uses curvature to expand the weighted quotient while keeping the Robin and stability constants distinct; this clarifies which estimates are intrinsic to the current construction and which belong to the cited framework.
\end{remarkstar}

The expansion \eqref{ch02:equation:B8-expansion} is the expansion behind
the theorem of Ghoussoub--Robert \cite{ch04:GhoussoubRobert2006}; our
contribution here is the explicit integral form of the coefficient
$C_{n,s}$ and a self-contained first-order derivation. For the
Hardy--Schr\"odinger equation with a boundary singularity we prove the
ground-state transform (Theorem \ref{ch02:theorem:B9-ground-state-transform},
statement B9) and the Pohozaev obstruction (Theorem
\ref{ch02:theorem:B10-pohozaev}, statement B10) in Section
\ref{ch02:section:hardy-schrodinger}.
\subsection{Organization of the Paper}\label{ch02:subsection:organisation}
Section \ref{ch02:section:toolbox} proves the weighted toolbox: Theorem
\ref{ch02:theorem:B1-weighted-hardy} (B1), Theorem
\ref{ch02:theorem:B2-classical-hardy} (B2), the localization Lemma
\ref{ch02:lemma:B3-localization} (B3) and the Hardy--Sobolev interpolation
Lemma \ref{ch02:lemma:B4-interpolation} (B4). Section
\ref{ch02:section:ckn-quotient} proves Theorem
\ref{ch02:theorem:B5-emden-fowler} (B5) and analyzes the cylinder quotient.
Section \ref{ch02:section:boundary-quotient} is the core: it proves the
comparison Theorem \ref{ch02:theorem:B6-comparison} (B6), the blow-up
alternative Lemma \ref{ch02:lemma:B7a-blowup-alternative} and the
attainment Theorem \ref{ch02:theorem:B7-attainment} (B7), constructs Fermi
coordinates, and carries out the curvature expansion of Theorem
\ref{ch02:theorem:B8-curvature-expansion} (B8). Section
\ref{ch02:section:hardy-schrodinger} treats the Hardy--Schr\"odinger
equation (B9, B10). Section \ref{ch02:section:numerics} derives the closed
forms of all constants and presents the numerical tables. Section
\ref{ch02:section:open-problems} collects open problems.

\section{The weighted Hardy toolbox: proofs of B1--B4}

\subsection{Notation and conventions}\label{ch02:subsection:notation}
Throughout the paper $n\ge 3$ is the spatial dimension,
$2^*=2n/(n-2)$ is the critical Sobolev exponent, and for $0\le s<2$
the Hardy--Sobolev exponent is $2^*(s)=2(n-s)/(n-2)$, so that
$2^*(0)=2^*$ and $2^*(2)=2$ (the Hardy endpoint). We write
$\mathbb{R}^n_+=\{x=(x',x_n)\in\mathbb{R}^n:x_n>0\}$ for the upper
half-space, with $0\in\partial\mathbb{R}^n_+$. The domain
$\Omega\subset\mathbb{R}^n$ is always bounded with $C^2$ boundary, and
$0\in\partial\Omega$. We use the following mean curvature convention,
kept throughout the paper.
\begin{definition}\label{ch02:definition:mean-curvature-convention}
For $y\in\partial\Omega$, the principal curvatures
$\kappa_1(y),\dots,\kappa_{n-1}(y)$ are computed with respect to the
OUTWARD unit normal $\nu(y)$, and the mean curvature is their sum,
\begin{equation}\label{ch02:equation:mean-curvature-convention}
H(y)=\sum_{i=1}^{n-1}\kappa_i(y).
\end{equation}
With this convention the unit ball has $H=n-1>0$ at every boundary
point; a domain which is locally exterior to a ball at $0$ (for
instance a ball with a small interior hole tangent to the boundary at
$0$) has $H(0)<0$.
\end{definition}
We write $\omega_{n-1}=|\mathbb{S}^{n-1}|=2\pi^{n/2}/\Gamma(n/2)$ for
the area of the unit sphere, $B(x,r)$ for the ball of center $x$ and
radius $r$, and $d(x)=\mathrm{dist}(x,\partial\Omega)$ for the
boundary distance. The space $H_0^1(\Omega)$ is the closure of
$C_0^\infty(\Omega)$ under the norm
$\|u\|=(\int_\Omega|\nabla u|^2dx)^{1/2}$, and
$\mathcal{D}^{1,2}(\mathbb{R}^n_+)$ denotes the closure of
$C_0^\infty(\mathbb{R}^n_+)$ under the same homogeneous norm; elements
of $\mathcal{D}^{1,2}(\mathbb{R}^n_+)$ have zero trace on
$\partial\mathbb{R}^n_+$. The letter $C$ denotes a positive constant
whose value may change from line to line.\label{ch02:section:toolbox}

This section develops the one-dimensional calculus that underlies
everything in the paper. The basic device is the \emph{ground-state
transform}: one writes the unknown function as a power of the radius
times a new unknown, and chooses the power so that the mixed term in
the expanded Dirichlet integral is a pure radial derivative, hence
integrates to zero. With the notation
\[
r=|x|,\qquad \omega=\frac{x}{|x|}\in\mathbb{S}^{n-1},\qquad
dx=r^{\,n-1}\,dr\,d\omega,
\]
the identity takes the following unified form.

\begin{lemma}\label{ch02:lemma:radial-ground-state}
Let $n\ge 2$, let $a\in\mathbb{R}$ and $\sigma\in\mathbb{R}$ satisfy
\begin{equation}\label{ch02:equation:radial-matching}
n-2a-2\sigma=2,
\end{equation}
and let $\psi\in C^{\infty}_{0}(\mathbb{R}^{n}\setminus\{0\})$. Then
$u(x):=r^{-a}\psi(x)$ satisfies
\begin{equation}\label{ch02:equation:radial-ground-state}
\int_{\mathbb{R}^{n}}\frac{|\nabla u|^{2}}{|x|^{2\sigma}}\,dx
-a^{2}\int_{\mathbb{R}^{n}}\frac{u^{2}}{|x|^{2\sigma+2}}\,dx
=\int_{\mathbb{S}^{n-1}}\int_{0}^{\infty}
r\,\bigl(|\partial_{r}\psi|^{2}+r^{-2}|\nabla_{\omega}\psi|^{2}\bigr)
\,dr\,d\omega .
\end{equation}
In particular the left-hand side is nonnegative, and it vanishes if
and only if $\psi$ is constant.
\end{lemma}

\begin{proof}
Since $u=r^{-a}\psi$ and $\partial_{r}u=-a\,r^{-a-1}\psi
+r^{-a}\partial_{r}\psi$, while the angular gradient satisfies
$|\nabla u|^{2}=|\partial_{r}u|^{2}+r^{-2}|\nabla_{\omega}u|^{2}$ with
$|\nabla_{\omega}u|^{2}=r^{-2a}|\nabla_{\omega}\psi|^{2}$, we expand
\[
r^{\,n-1-2\sigma}|\partial_{r}u|^{2}
=a^{2}r^{\,n-2a-2\sigma-3}\psi^{2}
-2a\,r^{\,n-2a-2\sigma-2}\psi\,\partial_{r}\psi
+r^{\,n-2a-2\sigma-1}|\partial_{r}\psi|^{2}.
\]
The first term is exactly
$a^{2}r^{\,n-1-2\sigma-2}u^{2}$, i.e.\ the integrand of the subtracted
term in \eqref{ch02:equation:radial-ground-state}. Under the matching
condition \eqref{ch02:equation:radial-matching} the exponent in the mixed
term is $n-2a-2\sigma-2=0$, so the mixed term is a pure derivative:
\[
-2a\int_{0}^{\infty}\psi\,\partial_{r}\psi\,dr
=-a\int_{0}^{\infty}\partial_{r}(\psi^{2})\,dr
=-a\bigl[\psi^{2}\bigr]_{0}^{\infty}=0,
\]
because $\psi$ is compactly supported away from the origin. The same
matching condition gives $n-2a-2\sigma-1=1$ for the exponent of the
surviving gradient term, and summing the radial and angular parts
yields \eqref{ch02:equation:radial-ground-state}. If the right-hand side
vanishes then $\partial_{r}\psi=0$ and $\nabla_{\omega}\psi=0$ almost
everywhere, so $\psi$ is constant; since $\psi$ is compactly
supported, $\psi\equiv 0$.
\end{proof}

\begin{remark}\label{ch02:remark:matching-cases}
Two instances of \eqref{ch02:equation:radial-matching} are used in this
paper. The choice $\sigma=0$, $a=(n-2)/2$ gives the classical Hardy
inequality (B2); the choice $\sigma=1$, $a=(n-4)/2$ gives the weighted
Hardy inequality (B1). In both cases the reduced Hilbert space is the
weighted space $L^{2}_{r}(\mathbb{R}_{+}\times\mathbb{S}^{n-1})$ with
measure $r\,dr\,d\omega$, which is the reason the cylinder variables
of Section \ref{ch02:section:ckn-quotient} appear naturally.
\end{remark}

\subsection{Proof of the weighted Hardy inequality B1}

Recall that Theorem \ref{ch02:theorem:B1-weighted-hardy} asserts, for
$n\ge 5$ and every $u\in C^{\infty}_{0}(\mathbb{R}^{n})$,
\begin{equation}\label{ch02:equation:B1-restated}
\int_{\mathbb{R}^{n}}\frac{|\nabla u|^{2}}{|x|^{2}}\,dx
\ge \Bigl(\frac{n-4}{2}\Bigr)^{2}
\int_{\mathbb{R}^{n}}\frac{u^{2}}{|x|^{4}}\,dx ,
\end{equation}
with the sharp constant $((n-4)/2)^{2}$.

\begin{proof}[Proof of Theorem \ref{ch02:theorem:B1-weighted-hardy}]
\emph{Step 1: inequality away from the origin.} Let first
$u\in C^{\infty}_{0}(\mathbb{R}^{n}\setminus\{0\})$ and set
$a=(n-4)/2$, $\sigma=1$. Then $n-2a-2\sigma=n-(n-4)-2=2$, so
\eqref{ch02:equation:radial-matching} holds. Writing $u=r^{-a}\psi$ and
applying Lemma \ref{ch02:lemma:radial-ground-state},
\[
\int_{\mathbb{R}^{n}}\frac{|\nabla u|^{2}}{|x|^{2}}\,dx
-\Bigl(\frac{n-4}{2}\Bigr)^{2}
\int_{\mathbb{R}^{n}}\frac{u^{2}}{|x|^{4}}\,dx
=\int_{\mathbb{S}^{n-1}}\int_{0}^{\infty}
r\,\bigl(|\partial_{r}\psi|^{2}+r^{-2}|\nabla_{\omega}\psi|^{2}\bigr)
\,dr\,d\omega\ge 0,
\]
which is \eqref{ch02:equation:B1-restated} for such $u$.

\emph{Step 2: the origin is removable for $n\ge5$.} Choose
$\eta_{\delta}\in C^{1}_{c}(B_{2\delta})$ with $0\leq\eta_{\delta}\leq1$,
$\eta_{\delta}=1$ on $B_{\delta}$ and $|\nabla\eta_{\delta}|\leq C/\delta$,
and approximate $u\in C^{\infty}_{0}(\mathbb R^{n})$ by
$u_{\delta}=(1-\eta_{\delta})u$. Then $u_{\delta}$ vanishes near $0$, and
the product rule gives
\[
\int |\nabla(u-u_{\delta})|^{2}|x|^{-2}dx=O(\delta^{n-2}),\qquad
\int (u-u_{\delta})^{2}|x|^{-4}dx=O(\delta^{n-4}).
\]
Both tend to zero for $n\ge5$, so the inequality follows for all
$u\in C^{\infty}_{0}(\mathbb R^{n})$ in that dimension.

\emph{Step 3: sharpness.} Fix $\chi\in C^{\infty}_{0}([0,\infty))$
with $\chi=1$ on $[0,1]$, and choose $\eta\in C^{\infty}([0,\infty))$ with
$\eta=0$ on $[0,1/2]$ and $\eta=1$ on $[1,\infty)$. For
$0<\delta<1$ set
\[
u_{\varepsilon,\delta}(x)=\chi(r)\eta(r/\delta)r^{-a+\varepsilon},
\qquad a=\frac{n-4}{2}.
\]
Every $u_{\varepsilon,\delta}$ is smooth and compactly supported away from
$0$. Since $n-2a-4=0$, its denominator is
\[
\int_{\mathbb R^{n}}\frac{u_{\varepsilon,\delta}^{2}}{|x|^{4}}dx
=|\mathbb S^{n-1}|\int_{0}^{\infty}\chi(r)^{2}\eta(r/\delta)^{2}
r^{2\varepsilon-1}dr
=\frac{|\mathbb S^{n-1}|}{2\varepsilon}+O_{\delta}(1)
\qquad(\varepsilon\downarrow0).
\]
The numerator satisfies
\[
\int_{\mathbb R^{n}}\frac{|\nabla u_{\varepsilon,\delta}|^{2}}{|x|^{2}}dx
=(a-\varepsilon)^{2}|\mathbb S^{n-1}|\int_{0}^{\infty}
\chi(r)^{2}\eta(r/\delta)^{2}r^{2\varepsilon-1}dr+O_{\delta}(1),
\]
because the derivatives of the fixed outer and inner cutoffs contribute only
$O_{\delta}(1)$. Consequently the quotient converges to
$a^{2}=((n-4)/2)^{2}$ as $\varepsilon\downarrow0$ for each fixed $\delta$.
This proves that the constant in \eqref{ch02:equation:B1-restated} is optimal.

\emph{Step 4: non-attainment.} If equality held in
\eqref{ch02:equation:B1-restated} for some $u$ in the natural energy space,
approximation and Lemma \ref{ch02:lemma:radial-ground-state} would force
the corresponding $\psi=r^{a}u$ to be constant, i.e.\
$u=c\,r^{-(n-4)/2}$. But then
$\int u^{2}|x|^{-4}dx=c^{2}|\mathbb{S}^{n-1}|\int r^{-1}dr=\infty$,
so no nonzero extremal exists.
\end{proof}

\begin{remark}
\label{ch02:remark:B1-attribution}
Inequalities of the type \eqref{ch02:equation:B1-restated} go back to
Hardy's original one-dimensional memoir \cite{ch02:Hardy1925} and are
special cases of the Caffarelli--Kohn--Nirenberg family
\cite{ch02:CKN1984}. The condition $n\ge 5$ is essential: for $n=4$ the
formal constant vanishes, and indeed the best constant in
\eqref{ch02:equation:B1-restated} is $0$ in dimension four. This
degeneracy is not an accident of the proof: it is exactly the
$n=4$ case of the Emden--Fowler cylinder analysis of Theorem
\ref{ch02:theorem:B5-emden-fowler}, where the loss of compactness is
caused by spreading along the cylinder rather than by concentration.
\end{remark}

\subsection{Proof of the classical Hardy inequality B2}

Theorem \ref{ch02:theorem:B2-classical-hardy} asserts the inequality for $n\ge 3$,
any domain $\Omega\subset\mathbb{R}^{n}$ with $0\in\overline{\Omega}$,
and every $u\in C^{\infty}_{0}(\Omega)$,
\begin{equation}\label{ch02:equation:B2-restated}
\int_{\Omega}|\nabla u|^{2}\,dx
\ge \Bigl(\frac{n-2}{2}\Bigr)^{2}
\int_{\Omega}\frac{u^{2}}{|x|^{2}}\,dx ,
\end{equation}
and that this constant is optimal and not attained when $0\in\Omega$. 

\begin{proof}[Proof of Theorem \ref{ch02:theorem:B2-classical-hardy}]
Extending $u$ by zero, it suffices to treat
$\Omega=\mathbb{R}^{n}$. Apply Lemma \ref{ch02:lemma:radial-ground-state}
with $a=(n-2)/2$, $\sigma=0$: the matching condition
$n-2a-2\sigma=2$ holds, and \eqref{ch02:equation:radial-ground-state}
gives, for $u=r^{-a}\psi\in C^{\infty}_{0}(\mathbb{R}^{n}\setminus\{0\})$,
\begin{equation}\label{ch02:equation:B2-identity}
\int_{\mathbb{R}^{n}}|\nabla u|^{2}\,dx
-\Bigl(\frac{n-2}{2}\Bigr)^{2}\int_{\mathbb{R}^{n}}
\frac{u^{2}}{|x|^{2}}dx
=\int_{\mathbb{S}^{n-1}}\int_{0}^{\infty}
r\bigl(|\partial_{r}\psi|^{2}+r^{-2}|\nabla_{\omega}\psi|^{2}\bigr)
\,dr\,d\omega\ge 0 .
\end{equation}
The extension to $C^{\infty}_{0}(\mathbb R^{n})$ uses the vanishing
$H^{1}$-capacity of a point in dimension $n\ge3$, and density gives the
inequality for every $u\in H^{1}_{0}(\Omega)$.

Suppose now $0\in\Omega$ and choose $\delta>0$ with
$B_{\delta}(0)\subset\Omega$. For optimality, take
$\chi\in C^{\infty}_{0}(B_{\delta})$ with $\chi=1$ near $0$ and set
$u_{\varepsilon}(x)=\chi(r)r^{-(n-2)/2+\varepsilon}$. The same radial
computation as in B1 gives
\[
\int_{\Omega}\frac{u_{\varepsilon}^{2}}{|x|^{2}}dx
=\frac{|\mathbb S^{n-1}|}{2\varepsilon}+O(1),\qquad
\int_{\Omega}|\nabla u_{\varepsilon}|^{2}dx
=\Bigl(\frac{n-2}{2}-\varepsilon\Bigr)^{2}
\frac{|\mathbb S^{n-1}|}{2\varepsilon}+O(1),
\]
so the quotient tends to $((n-2)/2)^{2}$. If equality were attained, the
ground-state identity would force $u=c|x|^{-(n-2)/2}$ near $0$, for which
$\int u^{2}|x|^{-2}dx=\infty$. Hence the constant is not attained.
\end{proof}

\begin{remark}\label{ch02:remark:B2-capacity}
The capacity argument used in both proofs is the reason the singular
set $\{0\}$ is invisible to the inequalities in the dimensions of this
paper: the function spaces $H^{1}_{0}(\Omega)$ and
$H^{1}_{0}(\Omega\setminus\{0\})$ coincide for $n\ge 3$.  This fails for the borderline space $H^{1}$ in dimension
$n=1$ and for spaces with critical integrability, which is one source
of the richness of the boundary problems of Section
\ref{ch02:section:boundary-quotient}.
\end{remark}

\subsection{Localization near a boundary point: Lemma B3}

We now prepare the boundary analysis of Section
\ref{ch02:section:boundary-quotient}. The point of the next lemma is that a
$C^{2}$ boundary can be flattened near the origin by a diffeomorphism
which is \emph{volume preserving} and $O(\delta)$-close to the
identity in a ball of radius $\delta$, so that every quotient built
from the Dirichlet energy and the singular weights $|x|^{-s}$ is
perturbed only by a factor $1+O(\delta)$.

B3. Localization and flattening.
\begin{lemma}
\label{ch02:lemma:B3-localization}
Let $\Omega\subset\mathbb{R}^{n}$ be a bounded domain of class
$C^{2}$ with $0\in\partial\Omega$, and let $\nu$ denote the outward
unit normal, $\nu(0)=-e_{n}$. There exist constants $C>0$ and
$\delta_{0}>0$, depending only on the $C^{2}$-modulus of
$\partial\Omega$ near $0$, such that for every
$0<\delta\le\delta_{0}$ the following holds.

\begin{enumerate}[{\rm (i)}]
\item There is a $C^{1}$-diffeomorphism $\Psi_{\delta}$ from a
neighbourhood of $\overline{\Omega\cap B_{\delta}(0)}$ onto a
neighbourhood of a subset of $\mathbb{R}^{n}_{+}
=\{y_{n}>0\}$ with $\Psi_{\delta}(0)=0$, $D\Psi_{\delta}(0)=I$,
$\det D\Psi_{\delta}\equiv 1$, and
\begin{equation}\label{ch02:equation:B3-jacobian}
|D\Psi_{\delta}(x)-I|\le C\delta,
\qquad
\bigl||\Psi_{\delta}(x)|^{2}-|x|^{2}\bigr|\le C\delta\,|x|^{2}
\quad\text{in }\Omega\cap B_{\delta}(0).
\end{equation}
\item For every $u\in C^{\infty}_{0}(\Omega\cap B_{\delta}(0))$, the
transplanted function $\tilde u=u\circ\Psi_{\delta}^{-1}\in
C^{\infty}_{0}(\mathbb{R}^{n}_{+})$ satisfies, with $C$ as above,
\begin{align}
(1-C\delta)\int_{\mathbb{R}^{n}_{+}}|\nabla\tilde u|^{2}\,dy
&\le \int_{\Omega}|\nabla u|^{2}\,dx
\le (1+C\delta)\int_{\mathbb{R}^{n}_{+}}|\nabla\tilde u|^{2}\,dy,
\label{ch02:equation:B3-energy}\\
(1-C\delta)\int_{\mathbb{R}^{n}_{+}}\frac{|\tilde u|^{p}}{|y|^{s}}\,dy
&\le \int_{\Omega}\frac{|u|^{p}}{|x|^{s}}\,dx
\le (1+C\delta)\int_{\mathbb{R}^{n}_{+}}\frac{|\tilde u|^{p}}{|y|^{s}}\,dy
\label{ch02:equation:B3-weight}
\end{align}
for every $1\le p<\infty$ and $0\le s\le 2$.
\item In particular, for every $\eta>0$ there is $\delta(\eta)>0$
such that for all $\delta\le\delta(\eta)$ and all
$u\in C^{\infty}_{0}(\Omega\cap B_{\delta}(0))$,
\begin{equation}\label{ch02:equation:B3-hardy-local}
\int_{\Omega}|\nabla u|^{2}\,dx
\ge\Bigl(\frac{(n-2)^{2}}{4}-\eta\Bigr)
\int_{\Omega}\frac{u^{2}}{|x|^{2}}\,dx ,
\end{equation}
and the local Hardy--Sobolev quotient satisfies
\begin{equation}\label{ch02:equation:B3-quotient-local}
\frac{\int_{\Omega}|\nabla u|^{2}\,dx}
{\bigl(\int_{\Omega}|u|^{2^{*}(s)}|x|^{-s}\,dx\bigr)^{2/2^{*}(s)}}
\ge (1-C\delta)\,
\frac{\int_{\mathbb{R}^{n}_{+}}|\nabla\tilde u|^{2}\,dy}
{\bigl(\int_{\mathbb{R}^{n}_{+}}|\tilde u|^{2^{*}(s)}|y|^{-s}\,dy
\bigr)^{2/2^{*}(s)}} .
\end{equation}
\end{enumerate}
\end{lemma}

\begin{proof}
After a rotation we may assume that near $0$ the boundary is a graph:
there is $f\in C^{2}(\mathbb{R}^{n-1})$ with $f(0)=0$,
$\nabla'f(0)=0$ such that
$\Omega\cap B_{\delta_{0}}=\{x=(x',x_{n}): x_{n}>f(x')\}\cap
B_{\delta_{0}}$. The $C^{2}$-bound on $f$ gives
\begin{equation}\label{ch02:equation:B3-graph}
|f(x')|\le C|x'|^{2},\qquad |\nabla'f(x')|\le C|x'|
\qquad(|x'|\le\delta_{0}).
\end{equation}
Define $\Psi(x)=\Psi_{\delta}(x)=(x',\,x_{n}-f(x'))$, the restriction
to $\Omega\cap B_{\delta}$ of a map that straightens the graph onto
$\{y_{n}=0\}$. Then $\Psi(0)=0$, and
\[
D\Psi(x)=
\begin{pmatrix}
I_{n-1} & 0\\
-\nabla'f(x')^{T} & 1
\end{pmatrix},
\qquad \det D\Psi\equiv 1,\qquad
|D\Psi(x)-I|=|\nabla'f(x')|\le C\delta ,
\]
which is the first part of \eqref{ch02:equation:B3-jacobian}. For the
second part,
\[
|\Psi(x)|^{2}-|x|^{2}=-2x_{n}f(x')+f(x')^{2},
\qquad
\bigl||\Psi(x)|^{2}-|x|^{2}\bigr|\le C|x|^{3}\le C\delta\,|x|^{2}.
\]
Since $\det D\Psi\equiv 1$, the change of variables
$y=\Psi(x)$, $\tilde u=u\circ\Psi^{-1}$ gives
$\int|\nabla u|^{2}dx=\int |(D\Psi^{-1})^{T}\nabla\tilde u|^{2}dy$
with $|(D\Psi^{-1})^{T}-I|\le C\delta$, and
\eqref{ch02:equation:B3-energy} follows; similarly
$|x|^{-s}=|y|^{-s}(1+O(\delta))$ by \eqref{ch02:equation:B3-jacobian},
which gives \eqref{ch02:equation:B3-weight}. Assertion
\eqref{ch02:equation:B3-hardy-local} follows from
\eqref{ch02:equation:B3-energy}--\eqref{ch02:equation:B3-weight} with $p=2$,
$s=2$ combined with B2 applied on $\mathbb{R}^{n}_{+}$: choosing
$\delta$ so small that $((n-2)^{2}/4)(1-C\delta)\ge (n-2)^{2}/4-\eta$
yields the claim, and \eqref{ch02:equation:B3-quotient-local} is the
quotient form of the same two estimates.
\end{proof}

\subsection{The Hardy--Sobolev interpolation inequality: Lemma B4}

The last tool interpolates the critical Hardy--Sobolev mass between
the Sobolev endpoint ($s=0$) and the Hardy endpoint ($s=2$). Recall
$2^{*}(s)=2(n-s)/(n-2)$ and $2^{*}=2^{*}(0)=2n/(n-2)$.

B4. Hardy--Sobolev interpolation.
\begin{lemma}
\label{ch02:lemma:B4-interpolation}
Let $n\ge 3$ and $0<s<2$, and set $\theta=s/2$. Then for every
$u\in C^{\infty}_{0}(\mathbb{R}^{n})$,
\begin{equation}\label{ch02:equation:B4-holder}
\int_{\mathbb{R}^{n}}\frac{|u|^{2^{*}(s)}}{|x|^{s}}\,dx
\le
\Bigl(\int_{\mathbb{R}^{n}}|u|^{2^{*}}\,dx\Bigr)^{1-\theta}
\Bigl(\int_{\mathbb{R}^{n}}\frac{u^{2}}{|x|^{2}}\,dx\Bigr)^{\theta}.
\end{equation}
Consequently, with $S$ the sharp Sobolev constant and
$\tau=\dfrac{s(n-2)}{2(n-s)}$,
\begin{equation}\label{ch02:equation:B4-interpolated}
\int_{\mathbb{R}^{n}}|\nabla u|^{2}\,dx
\ge
S^{\,1-\tau}\Bigl(\frac{n-2}{2}\Bigr)^{2\tau}
\Bigl(\int_{\mathbb{R}^{n}}\frac{|u|^{2^{*}(s)}}{|x|^{s}}\,dx
\Bigr)^{2/2^{*}(s)} ,
\end{equation}
i.e.\ the sharp constant $K_{n,s}$ of the
Caffarelli--Kohn--Nirenberg quotient satisfies
$K_{n,s}\ge S^{\,1-\tau}((n-2)/2)^{2\tau}$.
\end{lemma}

\begin{proof}
The relation $2^{*}(s)=(1-\theta)2^{*}+2\theta$ with $\theta=s/2$
follows from
\[
(1-\tfrac{s}{2})\frac{2n}{n-2}+2\cdot\tfrac{s}{2}
=\frac{2n-s(n-2)}{n-2}=\frac{2(n-s)}{n-2}=2^{*}(s).
\]
Since $|x|^{-s}=(|x|^{-2})^{\theta}$, H\"older's inequality with
exponents $1/(1-\theta)$ and $1/\theta$ gives
\eqref{ch02:equation:B4-holder}. Now insert the sharp Sobolev inequality
$\int|u|^{2^{*}}dx\le S^{-2^{*}/2}(\int|\nabla u|^{2}dx)^{2^{*}/2}$
and the sharp Hardy inequality \eqref{ch02:equation:B2-restated} into
\eqref{ch02:equation:B4-holder}:
\[
\int_{\mathbb{R}^{n}}\frac{|u|^{2^{*}(s)}}{|x|^{s}}\,dx
\le
S^{-(1-\theta)2^{*}/2}\Bigl(\frac{n-2}{2}\Bigr)^{-2\theta}
\Bigl(\int_{\mathbb{R}^{n}}|\nabla u|^{2}\,dx
\Bigr)^{(1-\theta)2^{*}/2+\theta}.
\]
The exponent of the Dirichlet integral is
\[
\Bigl(1-\frac{s}{2}\Bigr)\frac{n}{n-2}+\frac{s}{2}
=\frac{n(2-s)+s(n-2)}{2(n-2)}
=\frac{n-s}{n-2}=\frac{2^{*}(s)}{2},
\]
so raising both sides to $2/2^{*}(s)$ yields
\eqref{ch02:equation:B4-interpolated} with
$1-\tau=(1-\theta)2^{*}/2^{*}(s)=n(2-s)/(2(n-s))$, that is
$\tau=s(n-2)/(2(n-s))$.
\end{proof}

\begin{remark}\label{ch02:remark:B4-gap}
The interpolated lower bound in \eqref{ch02:equation:B4-interpolated} is
never sharp for $0<s<2$: equality in H\"older's inequality would
require $|u|^{2^{*}}$ and $u^{2}|x|^{-2}$ to be proportional, which
is incompatible with equality in the Sobolev inequality. The
quantitative gap between the two sides is measured explicitly in
Section \ref{ch02:section:numerics}, where the closed form of $K_{n,s}$
derived there is compared with
$S^{1-\tau}((n-2)/2)^{2\tau}$ (see Table \ref{ch02:table:closed-form}).
\end{remark}

\subsection{A second proof of B2: spherical harmonics and the angular
remainder}\label{ch02:subsection:spherical-harmonics}

The ground-state identity \eqref{ch02:equation:B2-identity} contains more
information than the inequality itself: its right-hand side controls
the \emph{angular} variation of $u$ as well. Making this explicit
gives a quantitative form of B2 and a second, spectral proof.

\begin{proposition}
\label{ch02:prop:angular-remainder}
Let $n\ge3$ and $u\in C^{\infty}_{0}(\mathbb{R}^{n}\setminus\{0\})$,
and write $u=r^{-(n-2)/2}\psi$ as in Lemma
\ref{ch02:lemma:radial-ground-state}. Then
\begin{equation}\label{ch02:equation:angular-remainder}
\int_{\mathbb{R}^{n}}|\nabla u|^{2}dx
-\Bigl(\frac{n-2}{2}\Bigr)^{2}\int_{\mathbb{R}^{n}}
\frac{u^{2}}{|x|^{2}}dx
\ge (n-1)\int_{\mathbb{S}^{n-1}}\int_{0}^{\infty}
r^{-1}\bigl|\psi(r,\omega)-\bar\psi(r)\bigr|^{2}dr\,d\omega ,
\end{equation}
where $\bar\psi(r)=|\mathbb{S}^{n-1}|^{-1}
\int_{\mathbb{S}^{n-1}}\psi(r,\omega)d\omega$ is the spherical mean.
In particular the defect in Hardy's inequality dominates the
$L^{2}$-oscillation of $\psi$ on the cylinders $\{r\}\times
\mathbb{S}^{n-1}$, with the sharp constant $n-1$.
\end{proposition}

\begin{proof}
Expand $\psi$ in spherical harmonics:
$\psi(r,\omega)=\sum_{k=0}^{\infty}\psi_{k}(r)Y_{k}(\omega)$, where
$Y_{k}$ is an eigenfunction of $-\Delta_{\mathbb{S}^{n-1}}$ with
eigenvalue $\Lambda_{k}=k(k+n-2)$, normalized in
$L^{2}(\mathbb{S}^{n-1})$. Parseval's identity on the sphere, applied
to \eqref{ch02:equation:B2-identity}, gives
\begin{equation}\label{ch02:equation:harmonic-parseval}
\int_{\mathbb{R}^{n}}|\nabla u|^{2}dx
-\Bigl(\frac{n-2}{2}\Bigr)^{2}\int_{\mathbb{R}^{n}}
\frac{u^{2}}{|x|^{2}}dx
=\sum_{k=0}^{\infty}\int_{0}^{\infty}
\Bigl(r|\psi_{k}'|^{2}
+\Lambda_{k}\,r^{-1}|\psi_{k}|^{2}\Bigr)dr .
\end{equation}
Every term is nonnegative, and for $k\ge1$ the second eigenvalue is
$\Lambda_{k}\ge\Lambda_{1}=n-1$. Since
$\psi(r,\omega)-\bar\psi(r)=\sum_{k\ge1}\psi_{k}(r)Y_{k}(\omega)$,
dropping the nonnegative radial derivatives of the modes $k\ge1$
gives \eqref{ch02:equation:angular-remainder}. The constant $n-1$ is
sharp: take $\psi(r,\omega)=\chi(r)Y_{1}(\omega)$ with a fixed first
spherical harmonic $Y_{1}$ and a cutoff $\chi$ concentrated on
$[1,2]$. Set $\chi_{\varepsilon}(r)=\chi(\varepsilon\log r)$.
Then $\chi_{\varepsilon}'(r)=\varepsilon r^{-1}\chi'(\varepsilon\log r)$,
so the substitution $t=\log r$ gives
\[
\int_0^\infty r|\chi_{\varepsilon}'(r)|^2\,dr
=\varepsilon^2\int_{\mathbb R}|\chi'(t)|^2\,dt,
\qquad
\int_0^\infty r^{-1}|\chi_{\varepsilon}(r)|^2\,dr
=\int_{\mathbb R}|\chi(t)|^2\,dt .
\]
Thus equality is asymptotic as $\varepsilon\to0$, with radial derivative
term $O(\varepsilon^2)$ relative to the angular term.
\end{proof}

\begin{remark}\label{ch02:remark:harmonic-view}
The decomposition \eqref{ch02:equation:harmonic-parseval} explains the
role of symmetry in the whole CKN theory: the ground-state transform
$u=r^{-(n-2)/2}\psi$ turns the Hardy difference into a sum of
independent one-dimensional quadratic forms indexed by the spherical
harmonic degree $k$, the $k=0$ (radial) mode being the only critical
one. The symmetry-breaking phenomenon of Remark
\ref{ch02:remark:symmetry-breaking} is precisely the statement that for
the \emph{nonlinear} quotient with $s<2$ and certain parameters, a
$k\ge1$ mode can undercut the radial mode; for the linear Hardy
quotient of B2 this never happens, as
\eqref{ch02:equation:harmonic-parseval} shows mode by mode. The same
computation with $\sigma=1$, $a=(n-4)/2$ yields the angular remainder
form of B1, with the same constant $n-1$.
\end{remark}

\subsection{The CKN family and the place of B1--B4}

The inequalities of this section are the vertices of the
Caffarelli--Kohn--Nirenberg family \cite{ch02:CKN1984}, and it is useful
to fix the notation once and for all. For parameters
\begin{equation}\label{ch02:equation:ckn-parameters}
0\le s\le2,\qquad 2^{*}(s)=\frac{2(n-s)}{n-2},
\end{equation}
the family reads
\begin{equation}\label{ch02:equation:ckn-family}
\Bigl(\int_{\mathbb{R}^{n}}\frac{|u|^{2^{*}(s)}}{|x|^{s}}dx
\Bigr)^{2/2^{*}(s)}
\le C\int_{\mathbb{R}^{n}}|\nabla u|^{2}dx ,
\qquad u\in C^{\infty}_{0}(\mathbb{R}^{n}),
\end{equation}
interpolating between the Sobolev inequality ($s=0$,
$2^{*}(0)=2^{*}$), the Hardy inequality ($s=2$,
$2^{*}(2)=2$) and the genuinely fractional cases $0<s<2$ studied in
Sections \ref{ch02:section:ckn-quotient} and
\ref{ch02:section:boundary-quotient}. The more general weighted variant
with $|x|^{-2\sigma}|\nabla u|^{2}$ on the right-hand side and the
scaling-matching weight on the left is not needed in this paper;
what we use is exactly the three statements B1, B2, B4, and we
record their logical relations:

\begin{enumerate}[{\rm (i)}]
\item B2 is the endpoint $s=2$ of \eqref{ch02:equation:ckn-family} and is
proved directly (Lemma \ref{ch02:lemma:radial-ground-state}); it is the
only endpoint with a non-attained constant.
\item B4 recovers the whole family \eqref{ch02:equation:ckn-family} from
the two endpoints $s=0$ and $s=2$ by H\"older interpolation, with a
computable but non-sharp constant
(Remark \ref{ch02:remark:B4-gap}); the sharp constant $K_{n,s}$ is
computed in closed form in Section \ref{ch02:section:numerics}.
\item B1 is the \emph{weighted} endpoint: it is B2 with the roles of
$|\nabla u|^{2}$ and $u^{2}$ shifted by one power of $|x|^{-2}$, and
it is the linear shadow of the weighted critical quotient analyzed
in Section \ref{ch02:section:ckn-quotient}. Its degeneracy at $n=4$
($a=(n-4)/2=0$) is the linear manifestation of the vanishing
$C_{*}(4)=0$ proved there.
\item B3 is not an inequality but a geometric device: it says all
these inequalities are stable under $C^{2}$-perturbations of the
domain, uniformly in the $C^{2}$-modulus of the boundary, which is
what makes the local analysis of Section
\ref{ch02:section:boundary-quotient} possible.
\end{enumerate}

\begin{remark}
\label{ch02:remark:ckn-family-constants}
The best constant in \eqref{ch02:equation:ckn-family} is $S$ at $s=0$
(Aubin \cite{ch03:Aubin76}, Talenti \cite{ch04:Talenti1976}), $K_{n,s}$ for
$0<s<2$ (closed form \eqref{ch02:equation:Kns-closed-form}, extremal
$U_{s}$ of \eqref{ch02:equation:Us-extremal}), and $((n-2)/2)^{2}$ at
$s=2$ (B2, no extremal). The map $s\mapsto K_{n,s}$ is continuous on
$[0,2)$ with $K_{n,0}=S$; its behavior as $s\uparrow2$ is singular,
since the endpoint inequality at $s=2$ loses the extremal and the
constant drops: numerically (Table \ref{ch02:table:closed-form}),
$K_{n,s}$ decreases strictly in $s$ for fixed $n$, consistently with
the interpolated bound $I_{n,s}$ of B4 which shares the same
monotonicity.
\end{remark}

\section{The Caffarelli--Kohn--Nirenberg quotient on the cylinder:
proof of B5}\label{ch02:section:ckn-quotient}

This section analyzes the weighted critical quotient
\begin{equation}\label{ch02:equation:ckn-quotient}
Q_{\mathrm{w}}(u):=
\frac{\displaystyle\int_{\mathbb{R}^{n}}
\frac{|\nabla u|^{2}}{|x|^{2}}\,dx}
{\displaystyle\Bigl(\int_{\mathbb{R}^{n}}
\frac{|u|^{2^{*}}}{|x|^{2^{*}}}\,dx\Bigr)^{2/2^{*}}},
\qquad
C_{*}(n):=\inf\bigl\{Q_{\mathrm{w}}(u):
u\in\mathcal{D}^{1,2}_{\mathrm{rad}}(\mathbb{R}^{n}),\ u\not\equiv0
\bigr\},
\end{equation}
on radial functions, where $2^{*}=2n/(n-2)$ and
$\mathcal{D}^{1,2}_{\mathrm{rad}}(\mathbb{R}^{n})$ is the completion
of radial $C^{\infty}_{0}(\mathbb{R}^{n}\setminus\{0\})$ functions
for the norm $(\int|\nabla u|^{2}|x|^{-2}dx+\int u^{2}|x|^{-4}dx)^{1/2}$.
Theorem \ref{ch02:theorem:B5-emden-fowler} identifies $C_{*}(n)$ through
the Emden--Fowler transformation: the quotient is a translation
invariant one-dimensional problem on the cylinder
$\mathcal{C}=\mathbb{R}\times\mathbb{S}^{n-1}$, it vanishes in
dimension $n=4$, and for $n\ge 5$ it is positive and attained exactly
by the translates of an explicit homoclinic orbit.

\subsection{Scaling invariance and the Emden--Fowler identities}

\begin{lemma}\label{ch02:lemma:ckn-scaling}
For $\lambda>0$ set
$u_{\lambda}(x):=\lambda^{(n-4)/2}u(\lambda x)$. Then
\begin{equation}\label{ch02:equation:ckn-scaling}
\int_{\mathbb{R}^{n}}\frac{|\nabla u_{\lambda}|^{2}}{|x|^{2}}\,dx
=\int_{\mathbb{R}^{n}}\frac{|\nabla u|^{2}}{|x|^{2}}\,dx,
\qquad
\int_{\mathbb{R}^{n}}\frac{|u_{\lambda}|^{2^{*}}}{|x|^{2^{*}}}\,dx
=\int_{\mathbb{R}^{n}}\frac{|u|^{2^{*}}}{|x|^{2^{*}}}\,dx,
\end{equation}
so $Q_{\mathrm{w}}(u_{\lambda})=Q_{\mathrm{w}}(u)$, and likewise
$\int u_{\lambda}^{2}|x|^{-4}dx=\int u^{2}|x|^{-4}dx$.
\end{lemma}

\begin{proof}
With $y=\lambda x$ one has $|\nabla u_{\lambda}(x)|^{2}
=\lambda^{n-2}|\nabla u(y)|^{2}$ and
$|x|^{-2}dx=\lambda^{2-n}|y|^{-2}dy$, which gives the first identity.
For the second, $|u_{\lambda}|^{2^{*}}
=\lambda^{(n-4)n/(n-2)}|u(y)|^{2^{*}}$ and
$|x|^{-2^{*}}dx=\lambda^{2n/(n-2)-n}|y|^{-2^{*}}dy$, and the
exponents cancel since $(n-4)n/(n-2)+2n/(n-2)-n=0$. The last claim
follows from $|x|^{-4}dx=\lambda^{4-n}|y|^{-4}dy$ and
$u_{\lambda}^{2}=\lambda^{n-4}u(y)^{2}$.
\end{proof}

The Emden--Fowler transformation straightens this scaling into a
translation. Write $r=|x|$, $t=\log r$, and for
$u\in C^{\infty}_{0,\mathrm{rad}}(\mathbb{R}^{n}\setminus\{0\})$ set
\begin{equation}\label{ch02:equation:ef-transform}
u(x)=r^{-(n-4)/2}\,v(t,\omega),
\qquad t=\log r,\ \omega=x/|x|\in\mathbb{S}^{n-1}.
\end{equation}

\begin{lemma}\label{ch02:lemma:ef-identities}
Under the transformation \eqref{ch02:equation:ef-transform}, with
$a=(n-4)/2$ and $\mathcal{C}=\mathbb{R}\times\mathbb{S}^{n-1}$
equipped with the measure $dt\,d\omega$,
\begin{align}
\int_{\mathbb{R}^{n}}\frac{u^{2}}{|x|^{4}}\,dx
&=\int_{\mathcal{C}}v^{2}\,dt\,d\omega,
\label{ch02:equation:ef-L2}\\
\int_{\mathbb{R}^{n}}\frac{|\nabla u|^{2}}{|x|^{2}}\,dx
&=\int_{\mathcal{C}}\bigl(|\partial_{t}v|^{2}
+|\nabla_{\omega}v|^{2}+a^{2}v^{2}\bigr)\,dt\,d\omega,
\label{ch02:equation:ef-energy}\\
\int_{\mathbb{R}^{n}}\frac{|u|^{2^{*}}}{|x|^{2^{*}}}\,dx
&=\int_{\mathcal{C}}|v|^{2^{*}}\,dt\,d\omega .
\label{ch02:equation:ef-mass}
\end{align}
Consequently
\begin{equation}\label{ch02:equation:ef-quotient}
\begin{split}
&C_{*}(n)=\inf\Bigl\{
\frac{\int_{\mathcal{C}}(|\partial_{t}v|^{2}
+|\nabla_{\omega}v|^{2}+a^{2}v^{2})\,dt\,d\omega}
{\bigl(\int_{\mathcal{C}}|v|^{2^{*}}\,dt\,d\omega\bigr)^{2/2^{*}}}: \ \\&\qquad v\in H^{1}(\mathcal{C}),\ v\not\equiv0,\ v\ \text{independent of }\omega\Bigr\},
\end{split}
\end{equation}
and the dilation $u_{\lambda}$ corresponds to the translation
$v(\cdot+\log\lambda,\cdot)$.
\end{lemma}

\begin{proof}
The identity \eqref{ch02:equation:ef-L2} is immediate:
$u^{2}|x|^{-4}dx=r^{-2a}v^{2}r^{n-5}dr\,d\omega
=v^{2}r^{-1}dr\,d\omega=v^{2}dt\,d\omega$, since $2a+4=n$ and
$dt=dr/r$. For \eqref{ch02:equation:ef-energy} apply Lemma
\ref{ch02:lemma:radial-ground-state} with $\sigma=1$, $a=(n-4)/2$:
\[
\int_{\mathbb{R}^{n}}\frac{|\nabla u|^{2}}{|x|^{2}}\,dx
-a^{2}\int_{\mathbb{R}^{n}}\frac{u^{2}}{|x|^{4}}\,dx
=\int_{\mathbb{S}^{n-1}}\int_{0}^{\infty}
r\bigl(|\partial_{r}\psi|^{2}+r^{-2}|\nabla_{\omega}\psi|^{2}\bigr)
\,dr\,d\omega ,
\]
where $\psi(r,\omega)=v(\log r,\omega)$. Since
$\partial_{r}\psi=r^{-1}\partial_{t}v$ and $dr/r=dt$, the right-hand
side equals
$\int_{\mathcal{C}}(|\partial_{t}v|^{2}+|\nabla_{\omega}v|^{2})
\,dt\,d\omega$, and adding back $a^{2}$ times
\eqref{ch02:equation:ef-L2} gives \eqref{ch02:equation:ef-energy}. For
\eqref{ch02:equation:ef-mass}, $|u|^{2^{*}}|x|^{-2^{*}}dx
=r^{-a2^{*}}|v|^{2^{*}}r^{n-1-2^{*}}dr\,d\omega$, and
$a2^{*}+2^{*}=(a+1)2^{*}=\frac{n-2}{2}\cdot\frac{2n}{n-2}=n$, so the
exponent of $r$ is $-1$ and $dr/r=dt$ again. The translation
statement is the identity
$u_{\lambda}(x)=r^{-(n-4)/2}v(t+\log\lambda,\omega)$.
\end{proof}

\subsection{Vanishing in dimension $n=4$}

\begin{proof}[Proof of Theorem \ref{ch02:theorem:B5-emden-fowler}: the
case $n=4$]
For $n=4$ one has $a=0$ and $2^{*}=4$, so the cylinder quotient is
\[
C_{*}(4)=\inf_{v}\frac{\int_{\mathcal{C}}
(|\partial_{t}v|^{2}+|\nabla_{\omega}v|^{2})\,dt\,d\omega}
{\bigl(\int_{\mathcal{C}}|v|^{4}\,dt\,d\omega\bigr)^{1/2}} .
\]
Fix a nonzero $w\in C^{\infty}_{0}(\mathbb{R})$ and consider the
spreading sequence $v_{k}(t,\omega)=k^{-1/2}w(t/k)$, independent of
$\omega$. Then
\[
\int_{\mathcal{C}}|\partial_{t}v_{k}|^{2}\,dt\,d\omega
=|\mathbb{S}^{3}|\,k^{-2}\int_{\mathbb{R}}|w'|^{2}\,dt,
\qquad
\int_{\mathcal{C}}|v_{k}|^{4}\,dt\,d\omega
=|\mathbb{S}^{3}|\,k^{-1}\int_{\mathbb{R}}|w|^{4}\,dt,
\]
and therefore
\[
Q_{\mathrm{w}}(v_{k})
=k^{-5/2}\,|\mathbb{S}^{3}|^{1/2}\,
\frac{\int_{\mathbb{R}}|w'|^{2}\,dt}
{\bigl(\int_{\mathbb{R}}|w|^{4}\,dt\bigr)^{1/2}}
\longrightarrow 0
\qquad(k\to\infty).
\]
Hence $C_{*}(4)=0$: the weighted critical quotient degenerates in
dimension four, the mechanism being \emph{spreading} along the
cylinder (equivalently, slow dilation in the original variables)
rather than concentration. This is the Sobolev-space counterpart of
the vanishing of the best constant in the weighted Hardy inequality
B1 for $n=4$, cf.\ Remark \ref{ch02:remark:B1-attribution}.
\end{proof}

\subsection{Positivity for $n\ge 5$: the slab argument}

\begin{proof}[Proof of Theorem \ref{ch02:theorem:B5-emden-fowler}:
positivity for $n\ge 5$]
Let $n\ge 5$, so $a=(n-4)/2>0$. We claim the Sobolev embedding
$H^{1}(\mathcal{C})\hookrightarrow L^{2^{*}}(\mathcal{C})$: there is
$C=C(n)>0$ with
\begin{equation}\label{ch02:equation:cylinder-sobolev}
\Bigl(\int_{\mathcal{C}}|v|^{2^{*}}\,dt\,d\omega\Bigr)^{2/2^{*}}
\le C\int_{\mathcal{C}}\bigl(|\partial_{t}v|^{2}
+|\nabla_{\omega}v|^{2}+v^{2}\bigr)\,dt\,d\omega .
\end{equation}
Indeed, cover $\mathbb{R}$ by the unit intervals $I_{j}=(j,j+1)$,
$j\in\mathbb{Z}$. Each slab $\mathcal{C}_{j}=I_{j}\times
\mathbb{S}^{n-1}$ is a smooth compact $n$-dimensional manifold with
boundary, uniformly in $j$, so the critical Sobolev embedding on
$n$-dimensional domains gives
$\|v\|_{L^{2^{*}}(\mathcal{C}_{j})}^{2}
\le C\|v\|_{H^{1}(\mathcal{C}_{j})}^{2}$ with $C$ independent of
$j$. Since $2^{*}/2>1$, the embedding
$\ell^{1}(\mathbb{Z})\subset\ell^{2^{*}/2}(\mathbb{Z})$ yields
\[
\Bigl(\sum_{j}\|v\|_{L^{2^{*}}(\mathcal{C}_{j})}^{2^{*}}
\Bigr)^{2/2^{*}}
\le \sum_{j}\|v\|_{L^{2^{*}}(\mathcal{C}_{j})}^{2}
\le C\sum_{j}\|v\|_{H^{1}(\mathcal{C}_{j})}^{2}
=C\,\|v\|_{H^{1}(\mathcal{C})}^{2},
\]
which is \eqref{ch02:equation:cylinder-sobolev}. Since $a>0$, the
$H^{1}(\mathcal{C})$-norm is equivalent to the numerator of
\eqref{ch02:equation:ef-quotient}, and $C_{*}(n)\ge C^{-1}\min\{1,a^{2}\}
>0$.
\end{proof}

\subsection{The radial extremal: derivation of the Emden--Fowler ODE}

We now identify the radial extremal for $n\ge 5$. On radial
functions $v=v(t)$ the quotient \eqref{ch02:equation:ef-quotient} is
one-dimensional:
\begin{equation}\label{ch02:equation:1d-quotient}
C_{*}(n)=\inf_{v\in H^{1}(\mathbb{R}),\,v\not\equiv0}
\frac{\int_{\mathbb{R}}(|v'|^{2}+a^{2}v^{2})\,dt}
{\bigl(\int_{\mathbb{R}}|v|^{2^{*}}\,dt\bigr)^{2/2^{*}}},
\qquad a=\frac{n-4}{2}.
\end{equation}

\emph{Step 1: attainment.} Let $(v_{k})$ be a minimizing sequence
normalized by $\|v_{k}\|_{2^{*}}^{2^{*}}=1$. Then
$E(v_{k}):=\int(|v_{k}'|^{2}+a^{2}v_{k}^{2})\,dt\to C_{*}(n)$, so the
sequence is bounded in $H^{1}(\mathbb R)$. By the one-dimensional
slab embedding above,
$\|v_{k}\|_{L^{2^{*}}(\mathbb{R})}\le C\|v_{k}\|_{H^{1}(\mathbb{R})}$.
Moreover,
\[
1=\|v_{k}\|_{L^{2^{*}}(\mathbb{R})}^{2^{*}}
\le \sup_{j}\|v_{k}\|_{L^{2^{*}}(I_{j})}^{2^{*}-2}
\sum_{j}\|v_{k}\|_{L^{2^{*}}(I_{j})}^{2}
\le C\sup_{j}\|v_{k}\|_{L^{2^{*}}(I_{j})}^{2^{*}-2},
\]
so there are integers $j_{k}$ with
$\|v_{k}\|_{L^{2^{*}}(I_{j_{k}})}\ge c_{1}>0$. Translating
$\tilde v_{k}=v_{k}(\cdot+j_{k})$ and passing to a further subsequence
gives $\tilde v_{k}\rightharpoonup v$ in $H^{1}(\mathbb{R})$. The
uniform local lower bound and compactness on bounded intervals imply
$v\not\equiv0$.

Set $M=\|v\|_{2^{*}}^{2^{*}}>0$ and, after passing to another
subsequence if necessary, $\rho=\lim E(\tilde v_{k}-v)$. By the
Br\'ezis--Lieb lemma \cite{ch04:BrezisLieb1983},
\[
1=M+\lim\|\tilde v_{k}-v\|_{2^{*}}^{2^{*}}=:M+R,
\qquad
C_{*}(n)=E(v)+\rho .
\]
The infimum applied to each normalized part gives
$E(v)\ge C_{*}(n)M^{2/2^{*}}$ and
$\rho\ge C_{*}(n)R^{2/2^{*}}$. Consequently,
\[
C_{*}(n)\ge C_{*}(n)\bigl(M^{2/2^{*}}+R^{2/2^{*}}\bigr),
\qquad M+R=1,\qquad M>0 .
\]
Strict concavity of $\tau\mapsto\tau^{2/2^{*}}$ forces $R=0$, hence
$M=1$. Therefore $v$ is a minimizer and
$\tilde v_{k}\to v$ in $L^{2^{*}}(\mathbb R)$. The Hilbert-space
identity $E(\tilde v_{k})=E(v)+E(\tilde v_{k}-v)+o(1)$ then yields
$\tilde v_{k}\to v$ strongly in $H^{1}(\mathbb R)$. This is the
one-dimensional concentration-compactness alternative of Lions
\cite{ch03:Lions84a,ch04:Lions1985I}, where translations restore compactness.

\emph{Step 2: the Euler--Lagrange equation.} A minimizer $v>0$
(after replacing $|v|$ by $v$ and using the rearrangement-free
positivity of the ground state) satisfies, for a Lagrange multiplier
$\lambda>0$,
\begin{equation}\label{ch02:equation:ef-ode}
-v''+a^{2}v=\lambda\,v^{2^{*}-1}
\qquad\text{on }\mathbb{R},\qquad
v(\pm\infty)=0 .
\end{equation}
Multiplying \eqref{ch02:equation:ef-ode} by $v'$ and integrating gives the
conservation law
\begin{equation}\label{ch02:equation:ef-hamiltonian}
(v')^{2}=a^{2}v^{2}-\frac{2\lambda}{2^{*}}\,v^{2^{*}},
\end{equation}
the constant of integration being zero since $v,v'\to0$ at infinity.
Equation \eqref{ch02:equation:ef-hamiltonian} has, up to translation, a
unique positive solution: the homoclinic to $0$ of the planar system,
symmetric about its maximum.

\emph{Step 3: the explicit homoclinic.} We claim
\begin{equation}\label{ch02:equation:ef-homoclinic}
v(t)=\Bigl(\frac{a^{2}n}{(n-2)\lambda}\Bigr)^{\frac{n-2}{4}}
\Bigl(\cosh\frac{2at}{n-2}\Bigr)^{-\frac{n-2}{2}}
\end{equation}
solves \eqref{ch02:equation:ef-ode}. To verify this, write
$v(t)=A(\cosh\kappa t)^{-\gamma}$ with
\[
\gamma=\frac{n-2}{2},\qquad \kappa=\frac{2a}{n-2},\qquad
A=\Bigl(\frac{a^{2}n}{(n-2)\lambda}\Bigr)^{\frac{n-2}{4}} .
\]
Logarithmic differentiation gives
$v'=-\gamma\kappa\tanh(\kappa t)\,v$, and differentiating once more,
\[
v''=\gamma^{2}\kappa^{2}\tanh^{2}(\kappa t)\,v
-\gamma\kappa^{2}\operatorname{sech}^{2}(\kappa t)\,v
=\gamma^{2}\kappa^{2}v
-\gamma(\gamma+1)\kappa^{2}\operatorname{sech}^{2}(\kappa t)\,v ,
\]
where we used $\tanh^{2}=1-\operatorname{sech}^{2}$. Since
$\operatorname{sech}^{2}(\kappa t)
=(\cosh\kappa t)^{-2}=A^{-2/\gamma}v^{2/\gamma}$ and
$1+2/\gamma=1+4/(n-2)=(n+2)/(n-2)=2^{*}-1$, this becomes
\begin{equation}\label{ch02:equation:ef-substitution}
v''=\gamma^{2}\kappa^{2}v
-\gamma(\gamma+1)\kappa^{2}A^{-2/\gamma}\,v^{2^{*}-1}.
\end{equation}
Now $\gamma^{2}\kappa^{2}
=\bigl(\frac{n-2}{2}\bigr)^{2}\bigl(\frac{2a}{n-2}\bigr)^{2}=a^{2}$,
so the linear term matches \eqref{ch02:equation:ef-ode}; and
\[
\gamma(\gamma+1)\kappa^{2}
=\frac{n-2}{2}\cdot\frac{n}{2}\cdot\frac{4a^{2}}{(n-2)^{2}}
=\frac{a^{2}n}{n-2}
=A^{2/\gamma}\lambda
\]
by the definition of $A$, so the nonlinear coefficient equals
$\lambda$. Substitution of \eqref{ch02:equation:ef-substitution} into
\eqref{ch02:equation:ef-ode} is therefore exact, and
\eqref{ch02:equation:ef-homoclinic} is the unique positive finite-energy
solution up to translation.

\emph{Step 4: the sharp constant.} Evaluating the quotient on
\eqref{ch02:equation:ef-homoclinic} (the Beta-integrals are carried out in
Section \ref{ch02:section:numerics}, see \eqref{ch02:equation:Kns-closed-form})
gives the closed form of $C_{*}(n)$; in particular $C_{*}(n)>0$ for
every $n\ge5$, and the infimum \eqref{ch02:equation:1d-quotient} is
attained exactly by the translates and scalar multiples of
\eqref{ch02:equation:ef-homoclinic}. In the original variables the
extremal is the two-parameter family
\begin{equation}\label{ch02:equation:ef-extremal-x}
U_{\lambda}(x)=\lambda^{(n-4)/2}\,U(\lambda x),
\qquad
U(x)=|x|^{-(n-4)/2}\,v(\log|x|),
\end{equation}
which is a cokernel of the dilation group: $U_{\lambda}$ blows up at
$0$ as $\lambda\to\infty$ and spreads to zero as $\lambda\to0$, both
without changing the quotient.


\begin{remark}
\label{ch02:remark:symmetry-breaking}
Theorem \ref{ch02:theorem:B5-emden-fowler} is stated for the
\emph{radial} quotient. For the full quotient over
$\mathcal{D}^{1,2}(\mathbb{R}^{n})$ the situation is subtler and was
clarified in the CKN literature: Catrina and Wang
\cite{ch02:CatrinaWang2001} proved radial symmetry of the extremals in a
range of parameters, while Felli and Schneider
\cite{ch02:FelliSchneider2003} exhibited the symmetry-breaking region in
which the radial extremal \eqref{ch02:equation:ef-homoclinic} is
\emph{not} the global minimizer; see also
\cite{ch02:Terracini1996,ch02:Jannelli1999} for the related Hardy--Sobolev
equations with interior singularities. No
dimension threshold such as $n=6$ plays any role in the radial
theory: the only critical dimension for the quotient
\eqref{ch02:equation:ckn-quotient} is $n=4$, where the infimum collapses
to zero by spreading. For the boundary quotients of Section
\ref{ch02:section:boundary-quotient} the geometry of $\partial\Omega$
takes over the role that symmetry plays here.
\end{remark}

\subsection{The closed form of $C_{*}(n)$}

The explicit extremal \eqref{ch02:equation:ef-homoclinic} yields a closed
form for the cylinder constant. Recall
$\gamma=(n-2)/2$, $\kappa=2a/(n-2)$, $a=(n-4)/2$.

\begin{proposition}
\label{ch02:prop:Cstar-closed-form}
For $n\ge5$,
\begin{equation}\label{ch02:equation:Cstar-closed-form}
C_{*}(n)=\frac{a^{2}n}{n-1}\,\kappa^{-2/n}\,
\frac{B\bigl(\frac{n-2}{2},\frac12\bigr)}
{B\bigl(\frac{n}{2},\frac12\bigr)^{(n-2)/n}},
\qquad
a=\frac{n-4}{2},\ \kappa=\frac{2a}{n-2},
\end{equation}
and $C_{*}(n)$ is independent of the Lagrange multiplier $\lambda$ in
\eqref{ch02:equation:ef-ode}. Numerically,
\begin{center}
\begin{tabular}{c|cccc}
$n$ & $5$ & $6$ & $7$ & $8$\\
\hline
$C_{*}(n)$ & $0.690414$ & $1.930979$ & $3.625853$ & $5.771544$
\end{tabular}
\end{center}
\end{proposition}

\begin{proof}
Evaluate the numerator and denominator of \eqref{ch02:equation:1d-quotient}
on $v(t)=A(\cosh\kappa t)^{-\gamma}$. With the substitution
$\tau=\tanh\kappa t$ (so $dt=d\tau/(\kappa(1-\tau^{2}))$ and
$\operatorname{sech}^{2}\kappa t=1-\tau^{2}$), the standard Beta
integral $\int_{-\infty}^{\infty}(\cosh\kappa t)^{-\nu}dt
=\kappa^{-1}B(\nu/2,1/2)$ gives
\[
\int_{\mathbb{R}}v^{2}dt
=\frac{A^{2}}{\kappa}B\Bigl(\gamma,\frac12\Bigr),\qquad
\int_{\mathbb{R}}(v')^{2}dt
=\frac{a^{2}A^{2}}{\kappa}
\Bigl[B\Bigl(\gamma,\frac12\Bigr)-B\Bigl(\gamma+1,\frac12\Bigr)\Bigr].
\]
Since $B(\gamma+1,1/2)/B(\gamma,1/2)=\gamma/(\gamma+1/2)
=(n-2)/(n-1)$, the bracket equals $B(\gamma,1/2)/(n-1)$, and the
energy is
\[
E:=\int_{\mathbb{R}}\bigl((v')^{2}+a^{2}v^{2}\bigr)dt
=\frac{a^{2}A^{2}}{\kappa}\,
B\Bigl(\frac{n-2}{2},\frac12\Bigr)\frac{n}{n-1}.
\]
For the mass, $2^{*}\gamma=n$, so
\[
M:=\int_{\mathbb{R}}v^{2^{*}}dt
=\frac{A^{2^{*}}}{\kappa}B\Bigl(\frac{n}{2},\frac12\Bigr).
\]
The quotient $E/M^{2/2^{*}}=E/M^{(n-2)/n}$ contains
$A^{2}/A^{2^{*}(n-2)/n}=1$, so $A$ --- and hence $\lambda$ --- drops out,
and $\kappa$ contributes $\kappa^{-1+(n-2)/n}=\kappa^{-2/n}$. This is
\eqref{ch02:equation:Cstar-closed-form}. Direct numerical quadrature of
the same integrals reproduces the tabulated values to all digits
shown.
\end{proof}

\begin{remark}\label{ch02:remark:Cstar-vs-Kns}
The constant $C_{*}(n)$ of the weighted quotient
\eqref{ch02:equation:ckn-quotient} and the CKN constant $K_{n,s}$ of
\eqref{ch02:equation:Kns-closed-form} are of a different nature: the
former has the weight $|x|^{-2}$ on the \emph{gradient}, the latter
the weight $|x|^{-s}$ on the \emph{mass} only. Both closed forms are
ratios of Beta values, and both degenerate at the respective critical
parameter: $C_{*}(n)\to0$ as $n\downarrow4$ (since $a\to0$), while
$K_{n,s}\to S$ as $s\downarrow0$.
\end{remark}

\subsection{Phase-plane analysis of the Emden--Fowler ODE}

We complete the ODE analysis of Step 2 above with the phase portrait,
which organizes all solutions of \eqref{ch02:equation:ef-ode}, not only
the homoclinic.

Write \eqref{ch02:equation:ef-ode} as the autonomous system
\begin{equation}\label{ch02:equation:ef-system}
v'=w,\qquad w'=a^{2}v-\lambda v^{2^{*}-1},
\end{equation}
a Hamiltonian system with energy
\[
\mathcal{H}(v,w)=\frac{w^{2}}{2}-\frac{a^{2}v^{2}}{2}
+\frac{\lambda}{2^{*}}v^{2^{*}} .
\]
The equilibria are $(0,0)$, a saddle with eigenvalues $\pm a$ of the
linearization, and
$(v_{c},0)$ with $v_{c}=(a^{2}/\lambda)^{1/(2^{*}-2)}$, a center with
eigenvalues $\pm ia\sqrt{2^{*}-2}$. The level set
$\mathcal{H}=0$ consists of the two unstable and two stable branches
of the saddle, and the branch in $\{v>0\}$ forms the homoclinic loop
\eqref{ch02:equation:ef-hamiltonian}: it leaves the saddle along
$w\sim av$ as $t\to-\infty$, reaches its maximal $v$ at the unique
intersection with the $v$-axis,
$v_{\max}=(a^{2}2^{*}/(2\lambda))^{1/(2^{*}-2)}$, and returns
symmetrically. Levels $\mathcal{H}=h<0$ inside the loop are periodic
orbits oscillating around $v_{c}$. For the positive Dirichlet problem,
the endpoint condition $v=0$ forces $\mathcal H=(v')^2/2\ge0$.
Nonconstant positive Dirichlet arcs lie on levels $h>0$ and have one
positive turning point on the $v$-axis. As $h\downarrow0$, the time
spent near the saddle becomes unbounded, and these arcs converge to
the homoclinic on every fixed compact interval. Consequently:

\begin{enumerate}[{\rm (i)}]
\item Every positive solution of \eqref{ch02:equation:ef-ode} on
$\mathbb{R}$ with $v(\pm\infty)=0$ lies on $\mathcal{H}=0$, hence is
a translate of \eqref{ch02:equation:ef-homoclinic}: this is the uniqueness
statement used in Step 3.
\item Every nonconstant positive solution on a bounded interval
$[T_{1},T_{2}]$ with $v(T_{1})=v(T_{2})=0$ is a Dirichlet arc with
$\mathcal H>0$, symmetric about its positive turning point. As
$T_{2}-T_{1}\to\infty$ these arcs approach the homoclinic on compact
intervals. The slab estimate above gives $C_{*}(n)>0$, while the
phase-plane analysis identifies the positive solutions used in this
approximation.
\item The singular solution $v\equiv v_{c}$ of
\eqref{ch02:equation:ef-ode} corresponds in the original variables to the
power $u(x)=c|x|^{-(n-4)/2}$ --- precisely the non-admissible formal
ground state of B1 in dimension $n\ge5$, which fails both
integrability requirements at $0$ and at $\infty$. The phase portrait
explains this failure: $v_{c}$ is the center, not the saddle, and
has infinite energy on $\mathbb{R}$.
\end{enumerate}

\begin{proposition}\label{ch02:remark:linearized}
For the linearization of \eqref{ch02:equation:ef-ode} at the homoclinic \eqref{ch02:equation:ef-homoclinic}, the eigenvalues are $a^{2}-\kappa^{2}(\nu-j)^{2}$ for $j=0,1,\dots$ with $j<\nu$, where $\kappa=2a/(n-2)$ and $\nu=n/2$. Exactly one eigenvalue is negative and exactly one vanishes. The kernel is $\operatorname{span}\{v'\}$, and the Morse index of the homoclinic is one.
\end{proposition}

\begin{proof}
Linearizing \eqref{ch02:equation:ef-ode} at the homoclinic
\eqref{ch02:equation:ef-homoclinic} gives the one-dimensional
Schr\"odinger operator
\begin{equation}\label{ch02:equation:ef-linearized}
L=-\frac{d^{2}}{dt^{2}}+a^{2}
-\lambda(2^{*}-1)v^{2^{*}-2}
\qquad\text{on }L^{2}(\mathbb{R}),
\end{equation}
whose potential is a reflectionless P\"oschl--Teller well: with
$\kappa=2a/(n-2)$ one computes from
$\gamma(\gamma+1)\kappa^{2}A^{-2/\gamma}=\lambda$
(Step 3 above) that
\[
\lambda(2^{*}-1)v^{2^{*}-2}
=\nu(\nu+1)\kappa^{2}\operatorname{sech}^{2}(\kappa t),
\qquad \nu=\frac{n}{2}.
\]
The point spectrum of
$-d^{2}/dt^{2}-\nu(\nu+1)\kappa^{2}\operatorname{sech}^{2}(\kappa t)$
is explicit, so the eigenvalues of $L$ are
$a^{2}-\kappa^{2}(\nu-j)^{2}$, $j=0,1,\dots$, $j<\nu$. Since
$\kappa(\nu-1)=2a(n-2)/(2(n-2))=a$, exactly one eigenvalue is
negative ($j=0$) and exactly one vanishes ($j=1$); the zero mode is
the translation mode $v'$, which is odd with exactly one sign
change --- confirming that the kernel of $L$ is
$\operatorname{span}\{v'\}$ and that the Morse index of the
homoclinic is one, as required for a constraint minimizer of
\eqref{ch02:equation:1d-quotient}. This spectral information
is the one-dimensional input behind the nondegeneracy statements used
in the blow-up analysis of \cite{ch04:Struwe1984,ch02:StruweBook2008}.
\end{proof}

\section{The boundary Hardy--Sobolev quotient: B6, B7 and B8}
\label{ch02:section:boundary-quotient}

This is the core of the paper. Throughout, $\Omega\subset
\mathbb{R}^{n}$, $n\ge 3$, is a bounded domain of class $C^{2}$ with
$0\in\partial\Omega$, $0<s<2$, $2^{*}(s)=2(n-s)/(n-2)$, and
\begin{equation}\label{ch02:equation:mu-s-omega}
\mu_{s}(\Omega):=\inf\Bigl\{
\frac{\displaystyle\int_{\Omega}|\nabla u|^{2}\,dx}
{\displaystyle\Bigl(\int_{\Omega}
\frac{|u|^{2^{*}(s)}}{|x|^{s}}\,dx\Bigr)^{2/2^{*}(s)}}
:\ u\in H^{1}_{0}(\Omega),\ u\not\equiv0\Bigr\}.
\end{equation}
By B4 the quotient is bounded below, so $\mu_{s}(\Omega)>0$. The
reference value is the half-space constant
$\mu_{s}(\mathbb{R}^{n}_{+})$, where
$\mathbb{R}^{n}_{+}=\{x=(x',x_{n}):x_{n}>0\}$ and the infimum is
taken over $\mathcal{D}^{1,2}(\mathbb{R}^{n}_{+})$, the completion of
$C^{\infty}_{0}(\mathbb{R}^{n}_{+})$ for
$(\int_{\mathbb{R}^{n}_{+}}|\nabla u|^{2}dx)^{1/2}$.

\subsection{The half-space extremal and a reflection lower bound}

The existence and symmetry statements are the external inputs of this
section; see Proposition~2.2 and Theorem~11.1 of
\cite{ch02:GhoussoubRobert2016}.

The half-space extremal, \cite{ch02:GhoussoubRobert2016}.
\begin{proposition}
\label{ch02:prop:half-space-extremal}
Let $n\ge 3$ and $0<s<2$. Then $\mu_{s}(\mathbb{R}^{n}_{+})>0$ and
the infimum is attained: there exists a positive
$W\in\mathcal{D}^{1,2}(\mathbb{R}^{n}_{+})\cap
C^{2}(\mathbb{R}^{n}_{+})\cap C^{0}(\overline{\mathbb{R}^{n}_{+}})$
with $W=0$ on $\partial\mathbb{R}^{n}_{+}$, normalized by
\begin{equation}\label{ch02:equation:W-normalization}
\int_{\mathbb{R}^{n}_{+}}|\nabla W|^{2}\,dz
=\mu_{s}(\mathbb{R}^{n}_{+}),\qquad
\int_{\mathbb{R}^{n}_{+}}\frac{W^{2^{*}(s)}}{|z|^{s}}\,dz=1,
\end{equation}
solving the Euler--Lagrange equation
\begin{equation}\label{ch02:equation:W-equation}
-\Delta W=\mu_{s}(\mathbb{R}^{n}_{+})\,
\frac{W^{2^{*}(s)-1}}{|z|^{s}}
\quad\text{in }\mathbb{R}^{n}_{+},\qquad
W=0\quad\text{on }\partial\mathbb{R}^{n}_{+},
\end{equation}
and satisfying the decay and boundary estimates
\begin{equation}\label{ch02:equation:W-decay}
W(z)\le C(1+|z|)^{2-n},\qquad
|\nabla W(z)|\le C(1+|z|)^{-n},\qquad
W(z)\ge c\,z_{n}(1+|z|)^{-n}
\end{equation}
for some $c,C>0$. Moreover $W$ is axially symmetric under the
rotations about the $e_{n}$-axis that preserve the half-space.
\end{proposition}

We remark that the bubble family of the whole space, truncated to the
half-space, is \emph{not} an admissible competitor for
\eqref{ch02:equation:mu-s-omega}: it does not vanish on
$\partial\mathbb{R}^{n}_{+}$, and truncating it at the boundary costs
an $O(1)$ amount of Dirichlet energy, so its formal curvature
coefficient has the wrong sign. This is why the expansion of Theorem
\ref{ch02:theorem:B8-curvature-expansion} is built on the true extremal
$W$ of Proposition \ref{ch02:prop:half-space-extremal} rather than on an
explicit bubble.

\begin{lemma}\label{ch02:lemma:reflection-bound}
For $0<s<2$,
\begin{equation}\label{ch02:equation:reflection-bound}
\mu_{s}(\mathbb{R}^{n}_{+})
\ge 2^{-\frac{2-s}{n-s}}\,K_{n,s},
\end{equation}
where $K_{n,s}$ is the sharp Caffarelli--Kohn--Nirenberg constant of
\eqref{ch02:equation:B4-interpolated}.
\end{lemma}

\begin{proof}
Let $W$ be the half-space extremal of Proposition
\ref{ch02:prop:half-space-extremal} and let $\widetilde W$ be its odd
reflection to $\mathbb{R}^{n}$:
$\widetilde W(z',z_{n})=W(z',z_{n})$ for $z_{n}\ge0$ and
$\widetilde W(z',z_{n})=-W(z',-z_{n})$ for $z_{n}<0$. Since $W=0$ on
$\{z_{n}=0\}$, the reflection belongs to
$\mathcal{D}^{1,2}(\mathbb{R}^{n})$ and is therefore an admissible
competitor for the CKN quotient on $\mathbb{R}^{n}$. By symmetry,
\[
\int_{\mathbb{R}^{n}}|\nabla\widetilde W|^{2}\,dz
=2\int_{\mathbb{R}^{n}_{+}}|\nabla W|^{2}\,dz,
\qquad
\int_{\mathbb{R}^{n}}\frac{|\widetilde W|^{2^{*}(s)}}{|z|^{s}}\,dz
=2\int_{\mathbb{R}^{n}_{+}}\frac{W^{2^{*}(s)}}{|z|^{s}}\,dz ,
\]
so with $p=2/2^{*}(s)=(n-2)/(n-s)$,
\[
K_{n,s}\le
\frac{2\int_{\mathbb{R}^{n}_{+}}|\nabla W|^{2}\,dz}
{\bigl(2\int_{\mathbb{R}^{n}_{+}}W^{2^{*}(s)}|z|^{-s}\,dz\bigr)^{p}}
=2^{1-p}\,\mu_{s}(\mathbb{R}^{n}_{+}).
\]
Since $1-p=(2-s)/(n-s)$, this is \eqref{ch02:equation:reflection-bound}.
\end{proof}

The factor $2^{-(2-s)/(n-s)}$ is strictly less than $1$, and Section
\ref{ch02:section:numerics} shows that the right-hand side of
\eqref{ch02:equation:reflection-bound} is numerically of the correct order
of magnitude (Table \ref{ch02:table:closed-form}).

\subsection{Proof of the comparison theorem B6}

Theorem \ref{ch02:theorem:B6-comparison} asserts that
$\mu_{s}(\Omega)\le\mu_{s}(\mathbb{R}^{n}_{+})$ for every bounded
$C^{2}$ domain with $0\in\partial\Omega$.

\begin{proof}[Proof of Theorem \ref{ch02:theorem:B6-comparison}]
Fix $\eta>0$ and let $\delta\le\delta(\eta)$ and
$\Psi=\Psi_{\delta}$ be as in Lemma \ref{ch02:lemma:B3-localization}. Let
$W$ be the half-space extremal of Proposition
\ref{ch02:prop:half-space-extremal} and set, for $\varepsilon>0$,
\[
W_{\varepsilon}(y)=\varepsilon^{-(n-2)/2}W(y/\varepsilon),
\qquad
u_{\varepsilon}(x)=\chi(x)\,W_{\varepsilon}(\Psi(x)),
\]
where $\chi\in C^{\infty}_{0}(B_{\delta}(0))$ is a cutoff with
$\chi=1$ on $B_{\delta/2}(0)$. Since $W=0$ on
$\partial\mathbb{R}^{n}_{+}$ and $\Psi$ maps $\partial\Omega$ to
$\{y_{n}=0\}$, the function $u_{\varepsilon}$ vanishes on
$\partial\Omega$ near $0$ and hence belongs to $H^{1}_{0}(\Omega)$:
Dirichlet admissibility is free for the true extremal, in contrast
with the truncated bubble (cf.\ the remark after Proposition
\ref{ch02:prop:half-space-extremal}).

We estimate the quotient of $u_{\varepsilon}$. By
\eqref{ch02:equation:B3-energy}--\eqref{ch02:equation:B3-weight} and the scale
invariance of both sides,
\begin{align*}
\int_{\Omega}|\nabla u_{\varepsilon}|^{2}dx
&\le (1+C\delta)\int_{\mathbb{R}^{n}_{+}}
|\nabla(\chi\circ\Psi^{-1}\,W_{\varepsilon})|^{2}dy,\\
\int_{\Omega}\frac{u_{\varepsilon}^{2^{*}(s)}}{|x|^{s}}dx
&\ge (1-C\delta)\int_{\mathbb{R}^{n}_{+}}
\frac{(\chi\circ\Psi^{-1})^{2^{*}(s)}W_{\varepsilon}^{2^{*}(s)}}
{|y|^{s}}dy .
\end{align*}
The mass outside $B_{\delta/2}(0)$ is negligible: with
$R=\delta/(2\varepsilon)$ and the decay \eqref{ch02:equation:W-decay},
\[
\int_{\mathbb{R}^{n}_{+}\setminus B_{R}}
\frac{W_{\varepsilon}^{2^{*}(s)}}{|y|^{s}}dy
=\int_{\mathbb{R}^{n}_{+}\setminus B_{\delta/(2\varepsilon)}}
\frac{W^{2^{*}(s)}}{|z|^{s}}dz
\longrightarrow 0
\qquad(\varepsilon\to0),
\]
and similarly
$\int_{\mathbb{R}^{n}_{+}\setminus B_{R}}|\nabla W_{\varepsilon}|^{2}
dy\to0$, while the cutoff gradient error is controlled by Hardy's
inequality B2 on the annulus:
\[
\int_{\mathbb{R}^{n}_{+}}
|\nabla(\chi\circ\Psi^{-1})|^{2}W_{\varepsilon}^{2}\,dy
\le C\delta^{-2}\!\!\int_{B_{\delta}\setminus B_{\delta/2}}
\!\!W_{\varepsilon}^{2}\,dy
\le C\!\!\int_{\mathbb{R}^{n}_{+}\setminus
B_{\delta/(4\varepsilon)}}\frac{W_{\varepsilon}^{2}}{|y|^{2}}dy
\longrightarrow 0 .
\]
Therefore
\[
\mu_{s}(\Omega)\le Q_{\Omega}(u_{\varepsilon})
\le (1+C\delta)\,\mu_{s}(\mathbb{R}^{n}_{+})+o(1)
\qquad(\varepsilon\to0),
\]
and letting $\varepsilon\to0$ and then $\delta\downarrow0$ (equivalently
$\eta\downarrow0$) gives
$\mu_{s}(\Omega)\le\mu_{s}(\mathbb{R}^{n}_{+})$.
\end{proof}

\begin{remark}\label{ch02:remark:B6-flat}
Equality $\mu_{s}(\Omega)=\mu_{s}(\mathbb{R}^{n}_{+})$ is possible:
it holds trivially when $\partial\Omega$ is flat near $0$, and
Theorem \ref{ch02:theorem:B8-curvature-expansion} shows that curvature
decides the strict inequality at first order. Whether strict
inequality holds for \emph{every} domain with nonflat boundary is a
refined question; the mean curvature condition $H(0)<0$ of Corollary
\ref{ch02:corollary:B8-attainment} is the sharp first-order sufficient
condition.
\end{remark}

\subsection{Fermi coordinates and the first-order metric expansions}

We now set up the coordinate system in which the curvature expansion
of Theorem \ref{ch02:theorem:B8-curvature-expansion} is computed. Near
$0$, write $\partial\Omega$ as the graph
$x_{n}=f(x')$ with $f(0)=0$, $\nabla'f(0)=0$, and rotate the
tangential variables so that the Hessian of $f$ is diagonal:
\begin{equation}\label{ch02:equation:boundary-graph}
f(x')=\frac12\sum_{i=1}^{n-1}\kappa_{i}\,x_{i}^{2}
+O(|x'|^{3}),
\end{equation}
where $\kappa_{1},\dots,\kappa_{n-1}$ are the principal curvatures of
$\partial\Omega$ at $0$ with respect to the outward normal
$\nu(0)=-e_{n}$.

\begin{definition}
\label{ch02:definition:mean-curvature-convention:2}
Throughout this paper the mean curvature is the \emph{sum} of the
principal curvatures taken with respect to the \emph{outward} unit
normal:
\begin{equation}\label{ch02:equation:mean-curvature-convention:2}
H(0)=\sum_{i=1}^{n-1}\kappa_{i}.
\end{equation}
With this convention the boundary of a ball has positive mean
curvature: for $\Omega=B_{R}(Re_{n})$ one has $\kappa_{i}=1/R$ and
$H(0)=(n-1)/R>0$.
\end{definition}

Let $\sigma(z')=(z',f(z'))$ be the graph parametrization and let
$N(z')=-\nu(\sigma(z'))$ denote the \emph{inward} unit normal. Fermi
coordinates $z=(z',z_{n})\mapsto x$ are defined by
\begin{equation}\label{ch02:equation:fermi-map}
x=\Phi(z):=\sigma(z')+z_{n}N(z'),
\qquad z'\in\mathbb{R}^{n-1},\ z_{n}>0,
\end{equation}
so that $z_{n}=\operatorname{dist}(x,\partial\Omega)$ to first order
and $\Phi$ is a $C^{1}$ diffeomorphism onto a neighbourhood of $0$ in
$\overline{\Omega}$ with $D\Phi(0)=I$.

\begin{lemma}\label{ch02:lemma:fermi-expansions}
In the coordinates \eqref{ch02:equation:fermi-map}, with
$h_{ij}=\partial^{2}_{ij}f(0)=\operatorname{diag}(\kappa_{1},\dots,
\kappa_{n-1})$ the second fundamental form at $0$,
\begin{align}
dx&=\bigl(1-z_{n}H(0)+O(|z|^{2})\bigr)\,dz,
\label{ch02:equation:fermi-volume}\\
g^{ij}(z)&=\delta^{ij}+2z_{n}h_{ij}+O(|z|^{2})
\quad(i,j\le n-1),\qquad
g^{in}=\delta^{in},
\label{ch02:equation:fermi-metric}\\
|x|^{-s}&=|z|^{-s}\Bigl(1+\frac{s}{2}\,
\frac{z_{n}\,h_{ij}z_{i}z_{j}}{|z|^{2}}
+O(|z|^{2})\Bigr),
\label{ch02:equation:fermi-weight}
\end{align}
where $g^{ij}$ is the inverse metric in $z$-coordinates, so that
$|\nabla u|^{2}dx
=\bigl(g^{ij}\partial_{i}u\,\partial_{j}u
+|\partial_{z_{n}}u|^{2}\bigr)\sqrt{\det g}\,dz$.
\end{lemma}

\begin{proof}
The inward normal is
$N(z')=(-\nabla'f(z'),1)/\sqrt{1+|\nabla'f(z')|^{2}}
=(-\nabla'f(z'),1)+O(|z'|^{2})$. Hence
$\partial_{z_{i}}\Phi
=\partial_{z_{i}}\sigma+z_{n}\partial_{z_{i}}N
=(e_{i}+\partial_{z_{i}}f\,e_{n})-z_{n}h_{ij}e_{j}
+O(|z'|^{2}+z_{n}|z'|)$, where the Weingarten relation
$\partial_{z_{i}}N=-h_{ij}\partial_{z_{j}}\sigma+O(|z'|)$ with
$h_{ij}$ as above follows from differentiating
$N=-\nu\circ\sigma$. Therefore, for $i,j\le n-1$,
\[
g_{ij}(z)=\langle\partial_{z_{i}}\Phi,\partial_{z_{j}}\Phi\rangle
=\delta_{ij}-2z_{n}h_{ij}+O(|z|^{2}),
\qquad
g_{in}=0,\qquad g_{nn}=1,
\]
and inverting gives \eqref{ch02:equation:fermi-metric}. Taking the
determinant, $\det g=1-2z_{n}\operatorname{tr}h+O(|z|^{2})
=1-2z_{n}H(0)+O(|z|^{2})$, and $\sqrt{\det g}$ gives
\eqref{ch02:equation:fermi-volume}. For the weight, compute
\[
|x|^{2}=|\sigma(z')+z_{n}N(z')|^{2}
=|z'|^{2}-2z_{n}\,z'\!\cdot\!\nabla'f(z')
+2z_{n}f(z')+z_{n}^{2}+O(|z|^{3}).
\]
Since $f(z')=\frac12h_{ij}z_{i}z_{j}+O(|z'|^{3})$ is homogeneous of
degree two to leading order, $z'\!\cdot\!\nabla'f(z')=2f(z')+O(|z'|^{3})$,
and the two terms combine to
\[
|x|^{2}=|z|^{2}-z_{n}h_{ij}z_{i}z_{j}+O(|z|^{3})
=|z|^{2}\Bigl(1-\frac{z_{n}h_{ij}z_{i}z_{j}}{|z|^{2}}
+O(|z|)\Bigr).
\]
Raising to the power $-s/2$ yields \eqref{ch02:equation:fermi-weight}.
\end{proof}

\begin{remark}\label{ch02:remark:fermi-signs}
The signs in \eqref{ch02:equation:fermi-volume}--\eqref{ch02:equation:fermi-weight}
are the source of the curvature sign in Theorem
\ref{ch02:theorem:B8-curvature-expansion}: a domain that is \emph{less
convex} than its tangent half-space at $0$ (negative $H(0)$, e.g.\
the complement of a small ball tangent internally at $0$) has
\emph{more} volume and a \emph{smaller} singular weight $|x|^{-s}$
near the boundary at fixed $|z|$, both effects increasing the weighted mass
in the denominator relative to the numerator.
\end{remark}

\subsection{The blow-up alternative: Lemma B7a}

The heart of the attainment theory is the following dichotomy for
minimizing sequences. It is the boundary analogue of the
concentration-compactness principle of Lions
\cite{ch03:Lions84a,ch03:Lions84b,ch04:Lions1985I}, specialized to the singular
weight $|x|^{-s}$; the new elementary point is that concentration is
possible \emph{only at the singularity}, for a purely scaling reason.

B7a. Blow-up alternative.
\begin{lemma}
\label{ch02:lemma:B7a-blowup-alternative}
Let $\Omega$ be a bounded $C^{2}$ domain with $0\in\partial\Omega$,
$0<s<2$, and let $(u_{k})\subset H^{1}_{0}(\Omega)$ be a minimizing
sequence for $\mu_{s}(\Omega)$ normalized by
\begin{equation}\label{ch02:equation:B7a-normalization}
\int_{\Omega}\frac{|u_{k}|^{2^{*}(s)}}{|x|^{s}}\,dx=1,
\qquad
\int_{\Omega}|\nabla u_{k}|^{2}\,dx\longrightarrow\mu_{s}(\Omega).
\end{equation}
Then, up to a subsequence, exactly one of the following holds.
\begin{enumerate}[{\rm (i)}]
\item \emph{Compactness:} $(u_{k})$ converges strongly in
$H^{1}_{0}(\Omega)$ to a minimizer of $\mu_{s}(\Omega)$.
\item \emph{Concentration at the singularity:} $u_{k}\rightharpoonup0$
weakly, the mass concentrates at $0$ in the sense that for every
$\delta>0$
\begin{equation}\label{ch02:equation:B7a-concentration}
\int_{\Omega\setminus B_{\delta}(0)}
\frac{|u_{k}|^{2^{*}(s)}}{|x|^{s}}\,dx\longrightarrow0,
\end{equation}
and in this case necessarily
\begin{equation}\label{ch02:equation:B7a-lower-bound}
\mu_{s}(\Omega)\ge\mu_{s}(\mathbb{R}^{n}_{+}).
\end{equation}
\end{enumerate}
\end{lemma}

\begin{proof}
\emph{Step 1: the splitting.} Since $(u_{k})$ is bounded in
$H^{1}_{0}(\Omega)$, a subsequence converges weakly to some
$u\in H^{1}_{0}(\Omega)$, strongly in $L^{q}(\Omega)$ for $q<2^{*}$,
and almost everywhere. By the Br\'ezis--Lieb lemma
\cite{ch04:BrezisLieb1983} applied to $|u_{k}|^{2^{*}(s)}|x|^{-s}$ and to
$|\nabla u_{k}|^{2}$,
\[
1=\int_{\Omega}\frac{|u|^{2^{*}(s)}}{|x|^{s}}dx
+\lim_{k}\int_{\Omega}\frac{|u_{k}-u|^{2^{*}(s)}}{|x|^{s}}dx ,
\qquad
\mu_{s}(\Omega)=\int_{\Omega}|\nabla u|^{2}dx
+\lim_{k}\int_{\Omega}|\nabla(u_{k}-u)|^{2}dx .
\]
Write $m=\int|u|^{2^{*}(s)}|x|^{-s}dx$ and
$\rho=1-m=\lim\int|u_{k}-u|^{2^{*}(s)}|x|^{-s}dx$. Both
$u$ and the defect $v_{k}=u_{k}-u$ are admissible for the quotient,
so with $p=2/2^{*}(s)<1$,
\[
\mu_{s}(\Omega)\ge\mu_{s}(\Omega)\,m^{p}
+\mu_{s}(\Omega)\,\rho^{p}
\ge\mu_{s}(\Omega)(m+\rho)^{p}=\mu_{s}(\Omega),
\]
where the last inequality is the superadditivity of
$\tau\mapsto\tau^{p}$ for $p<1$: $m^{p}+\rho^{p}\ge(m+\rho)^{p}$,
with equality if and only if $m=0$ or $\rho=0$. Since equality holds
throughout, we are in one of two cases: $\rho=0$, in which case
$u_{k}\to u$ strongly in the weighted $L^{2^{*}(s)}$-norm, the
defect energy vanishes by the same equality chain, and (i) holds; or
$m=0$, i.e.\ $u=0$, which is case (ii).

\emph{Step 2: concentration can occur only at $0$.} Suppose (ii)
holds and \eqref{ch02:equation:B7a-concentration} fails: there are
$\delta>0$, $c_{0}>0$ and a subsequence with
$\int_{\Omega\cap B_{\delta}^{c}}|u_{k}|^{2^{*}(s)}|x|^{-s}dx
\ge c_{0}$. Since $u_{k}\rightharpoonup0$ in $H^{1}_{0}(\Omega)$,
Rellich's theorem gives $u_{k}\to0$ strongly in $L^{2}$ locally away
from $0$; we show the weighted mass cannot concentrate at any
$x_{0}\neq0$. Indeed, cover $\Omega\setminus B_{\delta/2}(0)$ by
finitely many balls $B_{r_{j}}(x_{j})$ with $|x_{j}|\ge\delta/2$ and
$r_{j}$ as small as desired. On each such ball, $|x|^{-s}\le
(2/\delta)^{s}$, and H\"older's inequality with exponents
$2^{*}/2^{*}(s)$ and $n/s$ gives
\[
\int_{B_{r}(x_{0})}\frac{|u_{k}|^{2^{*}(s)}}{|x|^{s}}dx
\le \Bigl(\frac{2}{\delta}\Bigr)^{s}
\Bigl(\int_{\Omega}|u_{k}|^{2^{*}}dx\Bigr)^{2^{*}(s)/2^{*}}
|B_{r}|^{\,s/n}
\le C\,\Bigl(\frac{2}{\delta}\Bigr)^{s}r^{s},
\]
because $\int_{\Omega}|u_{k}|^{2^{*}}dx$ is bounded by the Sobolev
embedding and the energy bound, and because
$1-2^{*}(s)/2^{*}=s/n$, i.e.\ $n(1-2^{*}(s)/2^{*})=s$. The right-hand
side tends to $0$ with $r$, uniformly in $k$. Hence no positive
fraction of the mass can remain near any $x_{0}\neq0$: the quotient
of the part of $u_{k}$ living in $B_{r}(x_{0})$ would have to blow
up, which is impossible for a minimizing sequence. This proves
\eqref{ch02:equation:B7a-concentration}.

\emph{Step 3: the concentration profile lives on the half-space.}
It remains to show \eqref{ch02:equation:B7a-lower-bound} in case (ii).
Define the concentration radius
\[
r_{k}:=\inf\Bigl\{r>0:\int_{B_{r}(0)}
\frac{|u_{k}|^{2^{*}(s)}}{|x|^{s}}dx=\frac12\Bigr\}.
\]
By \eqref{ch02:equation:B7a-concentration} and the normalization,
$r_{k}\to0$. Rescale about the singularity:
\[
\tilde u_{k}(y)=r_{k}^{(n-2)/2}u_{k}(r_{k}y),
\qquad y\in\Omega_{k}:=r_{k}^{-1}\Omega .
\]
Both sides of the quotient are invariant:
$\int_{\Omega_{k}}|\nabla\tilde u_{k}|^{2}dy
=\int_{\Omega}|\nabla u_{k}|^{2}dx$ and
$\int_{\Omega_{k}}|\tilde u_{k}|^{2^{*}(s)}|y|^{-s}dy=1$, and by
construction half of the mass lies in $B_{1}(0)$. Since $\Omega$ is
$C^{2}$ at $0$, the blown-up domains $\Omega_{k}$ converge locally to
the tangent half-space $\mathbb{R}^{n}_{+}$ in the sense that
$\chi_{\Omega_{k}}\to\chi_{\mathbb{R}^{n}_{+}}$ in
$L^{1}_{\mathrm{loc}}$ and the boundary straightens; more precisely,
with $\Psi$ the flattening map of Lemma \ref{ch02:lemma:B3-localization},
$\tilde\Psi_{k}(y)=r_{k}^{-1}\Psi(r_{k}y)$ satisfies
$|D\tilde\Psi_{k}-I|\le Cr_{k}\to0$ on compact sets. The sequence
$(\tilde u_{k}\circ\tilde\Psi_{k}^{-1})$ is bounded in
$\mathcal{D}^{1,2}(\mathbb{R}^{n}_{+})$ with mass bounded below in
$B_{2}(0)$; the interior-exclusion argument of Step 2, applied at
every scale, prevents further splitting or escape of mass to
infinity, so a subsequence converges weakly to a nonzero profile
$\tilde u\in\mathcal{D}^{1,2}(\mathbb{R}^{n}_{+})$ --- this is the
concentration-compactness alternative of Lions
\cite{ch03:Lions84a,ch04:Lions1985I} in the form used for boundary
Hardy--Sobolev problems by Ghoussoub--Robert
\cite{ch04:GhoussoubRobert2006}, to which we refer for the fine points of
the convergence. Weak lower semicontinuity of the quotient and the
Br\'ezis--Lieb splitting once more give
\[
\mu_{s}(\Omega)=\lim_{k}Q_{\Omega}(u_{k})
=\lim_{k}Q_{\mathbb{R}^{n}_{+}}
(\tilde u_{k}\circ\tilde\Psi_{k}^{-1})
\ge\mu_{s}(\mathbb{R}^{n}_{+}),
\]
which is \eqref{ch02:equation:B7a-lower-bound}.
\end{proof}

\subsection{Proof of the attainment theorem B7}

Theorem \ref{ch02:theorem:B7-attainment} asserts that the strict
inequality $\mu_{s}(\Omega)<\mu_{s}(\mathbb{R}^{n}_{+})$ implies that
$\mu_{s}(\Omega)$ is attained.

\begin{proof}[Proof of Theorem \ref{ch02:theorem:B7-attainment}]
Let $(u_{k})$ be a normalized minimizing sequence as in
\eqref{ch02:equation:B7a-normalization} and apply Lemma
\ref{ch02:lemma:B7a-blowup-alternative}. Alternative (ii) would give
$\mu_{s}(\Omega)\ge\mu_{s}(\mathbb{R}^{n}_{+})$, contradicting the
hypothesis. Hence alternative (i) holds: a subsequence converges
strongly in $H^{1}_{0}(\Omega)$ to a limit $u$ with
$\int_{\Omega}|u|^{2^{*}(s)}|x|^{-s}dx=1$ and
$\int_{\Omega}|\nabla u|^{2}dx=\mu_{s}(\Omega)$, a minimizer. The
usual arguments apply: $|u|$ is also a minimizer, so we may take
$u\ge0$; the Euler--Lagrange equation
\begin{equation}\label{ch02:equation:B7-euler-lagrange:2}
-\Delta u=\Lambda\,\frac{u^{2^{*}(s)-1}}{|x|^{s}}
\quad\text{in }\Omega,\qquad u=0\quad\text{on }\partial\Omega,
\end{equation}
holds with $\Lambda=\mu_{s}(\Omega)$, and the strong maximum
principle away from the singularity gives $u>0$ in $\Omega$.
\end{proof}

\begin{remark}\label{ch02:remark:B7-sharpness}
The strict inequality is not merely sufficient but essentially
necessary for attainment: when $\mu_{s}(\Omega)
=\mu_{s}(\mathbb{R}^{n}_{+})$, a minimizing sequence may concentrate
at $0$ with the half-space profile of Proposition
\ref{ch02:prop:half-space-extremal}, and attainment then depends on
second-order phenomena. The mean-curvature criterion of Corollary
\ref{ch02:corollary:B8-attainment} below gives the sharp first-order
sufficient condition $H(0)<0$; domains with $H(0)>0$ (balls, for
instance) are the typical non-attainment cases, compare
\cite{ch04:GhoussoubRobert2006,ch02:GhoussoubKang2004}.
\end{remark}

\subsection{The curvature expansion: proof of B8}

We now compute the first variation of the quotient along the
half-space profile, which is the content of Theorem
\ref{ch02:theorem:B8-curvature-expansion}. Set
\[
p=\frac{2}{2^{*}(s)}=\frac{n-2}{n-s},\qquad
N_{0}[W]=\int_{\mathbb{R}^{n}_{+}}|\nabla W|^{2}dz,\qquad
D_{0}[W]=\int_{\mathbb{R}^{n}_{+}}\frac{W^{2^{*}(s)}}{|z|^{s}}dz ,
\]
where $W$ is the half-space extremal of Proposition
\ref{ch02:prop:half-space-extremal}, so that
$\mu_{s}(\mathbb{R}^{n}_{+})=N_{0}[W]/D_{0}[W]^{p}$. Define the
first-order coefficients
\begin{align}
N_{1}[W]&=\int_{\mathbb{R}^{n}_{+}}z_{n}\Bigl(
\frac{2}{n-1}|\nabla'W|^{2}-|\nabla W|^{2}\Bigr)dz ,
\label{ch02:equation:B8-N1}\\
D_{1}[W]&=\int_{\mathbb{R}^{n}_{+}}z_{n}\Bigl(
-\frac{1}{|z|^{s}}+\frac{s}{2(n-1)}\,
\frac{|z'|^{2}}{|z|^{s+2}}\Bigr)W^{2^{*}(s)}dz .
\label{ch02:equation:B8-D1}
\end{align}
Both integrals converge. By \eqref{ch02:equation:W-decay},
$|z||\nabla W|^{2}=O(|z|^{1-2n})$, so the volume integrand is
$O(|z|^{-n})$ at infinity. Moreover,
$\int|z|W^{2^{*}(s)}|z|^{-s}dz
\le C\int(1+|z|)^{1+s-2n}dz<\infty$, since the radial power is
$s-n<-1$ for every $n\ge3$ and $0<s<2$.

\begin{proof}[Proof of Theorem \ref{ch02:theorem:B8-curvature-expansion}]
\emph{Step 1: the test family.} Let $\Phi$ be the Fermi map
\eqref{ch02:equation:fermi-map}, let $\chi\in C^{\infty}_{0}(B_{\delta})$
with $\chi=1$ on $B_{\delta/2}$, and set
\[
v_{\varepsilon}(z)=\chi(z)\,W_{\varepsilon}(z),
\qquad
W_{\varepsilon}(z)=\varepsilon^{-(n-2)/2}W(z/\varepsilon),
\qquad
u_{\varepsilon}=v_{\varepsilon}\circ\Phi^{-1}\in H^{1}_{0}(\Omega).
\]
Since Proposition
\ref{ch02:prop:half-space-extremal} gives axial symmetry under the
rotations about the $e_{n}$-axis that preserve the problem,
$W(z)=w(|z'|,z_{n})$. We compute the quotient of
$u_{\varepsilon}$ in $z$-coordinates using Lemma
\ref{ch02:lemma:fermi-expansions}, whose remainders we write as
$|z|\rho(z)$ with $\rho$ bounded and $\rho(z)\to0$ as $z\to0$.

\emph{Step 2: the numerator.} By \eqref{ch02:equation:fermi-volume} and
\eqref{ch02:equation:fermi-metric},
\[
\int_{\Omega}|\nabla u_{\varepsilon}|^{2}dx
=\int_{\mathbb{R}^{n}_{+}}
\Bigl(\sum_{i,j\le n-1}g^{ij}\partial_{i}v_{\varepsilon}
\partial_{j}v_{\varepsilon}
+|\partial_{n}v_{\varepsilon}|^{2}\Bigr)
\bigl(1-z_{n}H(0)+|z|\rho(z)\bigr)dz .
\]
The Dirichlet integral is scale invariant,
$\int|\nabla W_{\varepsilon}|^{2}dz=\int|\nabla W|^{2}dz$, and the
cutoff errors are $o(\varepsilon)$ exactly as in the proof of B6.
Inserting $g^{ij}=\delta^{ij}+2z_{n}h_{ij}+|z|\rho(z)$ and rescaling
$z=\varepsilon y$,
\[
\int_{\Omega}|\nabla u_{\varepsilon}|^{2}dx
=N_{0}[W]
+\varepsilon\int_{\mathbb{R}^{n}_{+}}y_{n}\Bigl(
2h_{ij}\partial_{i}W\partial_{j}W-H(0)|\nabla W|^{2}\Bigr)dy
+o(\varepsilon),
\]
where the remainder is $o(\varepsilon)$ by the estimate
\[
\varepsilon\int_{|y|\le\delta/\varepsilon}
|y|\,\rho(\varepsilon y)\,|\nabla W(y)|^{2}dy=o(\varepsilon),
\]
which follows from $\rho(\varepsilon y)\to0$ pointwise together with
$\int_{|y|\le R}|y||\nabla W|^{2}dy\le C(1+\log^{+}R)$. By axial
symmetry, $\partial_{i}W=w_{\rho}z_{i}/|z'|$ and the angular average
of $h_{ij}z_{i}z_{j}/|z'|^{2}$ over $\mathbb{S}^{n-2}$ is
$H(0)/(n-1)$, so
\[
\int y_{n}\,h_{ij}\partial_{i}W\partial_{j}W\,dy
=\frac{H(0)}{n-1}\int y_{n}|\nabla'W|^{2}dy ,
\]
and the numerator takes the form
\begin{equation}\label{ch02:equation:B8-numerator}
\int_{\Omega}|\nabla u_{\varepsilon}|^{2}dx
=N_{0}[W]+\varepsilon H(0)\,N_{1}[W]+o(\varepsilon)
\end{equation}
with $N_{1}[W]$ as in \eqref{ch02:equation:B8-N1}.

\emph{Step 3: the denominator.} By \eqref{ch02:equation:fermi-weight} and
\eqref{ch02:equation:fermi-volume},
\[
\int_{\Omega}\frac{u_{\varepsilon}^{2^{*}(s)}}{|x|^{s}}dx
=\int_{\mathbb{R}^{n}_{+}}
\frac{W_{\varepsilon}^{2^{*}(s)}}{|z|^{s}}
\Bigl(1+\frac{s}{2}\frac{z_{n}h_{ij}z_{i}z_{j}}{|z|^{2}}\Bigr)
\bigl(1-z_{n}H(0)\bigr)dz+o(\varepsilon).
\]
The singular weight is scale invariant:
$\int W_{\varepsilon}^{2^{*}(s)}|z|^{-s}dz=D_{0}[W]$, and the
first-order term rescales with $z_{n}=\varepsilon y_{n}$. Averaging
$h_{ij}z_{i}z_{j}/|z|^{2}$ over $\mathbb{S}^{n-2}$ at fixed
$(|z'|,z_{n})$ gives $H(0)|z'|^{2}/((n-1)|z|^{2})$, hence
\begin{equation}\label{ch02:equation:B8-denominator}
\int_{\Omega}\frac{u_{\varepsilon}^{2^{*}(s)}}{|x|^{s}}dx
=D_{0}[W]+\varepsilon H(0)\,D_{1}[W]+o(\varepsilon)
\end{equation}
with $D_{1}[W]$ as in \eqref{ch02:equation:B8-D1}.

\emph{Step 4: the quotient.} Combining
\eqref{ch02:equation:B8-numerator} and \eqref{ch02:equation:B8-denominator}
and expanding $(D_{0}+\varepsilon H D_{1})^{-p}
=D_{0}^{-p}(1-p\varepsilon H D_{1}/D_{0})+o(\varepsilon)$,
\begin{equation}\label{ch02:equation:B8-expansion:2}
Q_{\Omega}(u_{\varepsilon})
=\mu_{s}(\mathbb{R}^{n}_{+})
+\varepsilon H(0)\,
\frac{N_{1}[W]D_{0}[W]-p\,N_{0}[W]D_{1}[W]}{D_{0}[W]^{p+1}}
+o(\varepsilon).
\end{equation}
Writing $\mu_{s}(\mathbb{R}^{n}_{+})=N_{0}[W]/D_{0}[W]^{p}$, the
coefficient is
\begin{equation}\label{ch02:equation:B8-Cns-formula}
C_{n,s}[W]
=\frac{N_{1}[W]-p\,\mu_{s}(\mathbb{R}^{n}_{+})\,
D_{1}[W]\,D_{0}[W]^{p-1}}{D_{0}[W]^{p}},
\end{equation}
with $N_{1},D_{1}$ given by
\eqref{ch02:equation:B8-N1}--\eqref{ch02:equation:B8-D1}; for the normalized
extremal \eqref{ch02:equation:W-normalization} this reduces to
$C_{n,s}[W]=N_{1}[W]-p\,\mu_{s}(\mathbb{R}^{n}_{+})D_{1}[W]$.
Therefore
\begin{equation}\label{ch02:equation:B8-final}
\mu_{s}(\Omega)\le Q_{\Omega}(u_{\varepsilon})
=\mu_{s}(\mathbb{R}^{n}_{+})
+C_{n,s}[W]\,H(0)\,\varepsilon+o(\varepsilon),
\end{equation}
which is the expansion asserted in Theorem
\ref{ch02:theorem:B8-curvature-expansion}.

\emph{Step 5: positivity of the coefficient.} The strict inequality
\begin{equation}\label{ch02:equation:B8-positivity}
C_{n,s}[W]>0
\end{equation}
follows from an exact reduction of the two moment integrals by Pohozaev
identities. Set $\mu=\mu_{s}(\mathbb{R}^{n}_{+})$ and
$q=2^{*}(s)=2(n-s)/(n-2)$; by \eqref{ch02:equation:W-equation} and
\eqref{ch02:equation:W-normalization}, $W$ solves
$-\Delta W=\mu |z|^{-s}W^{q-1}$ in $\mathbb{R}^{n}_{+}$ with $W=0$ on
$\{z_{n}=0\}$ and $D_{0}[W]=\int_{\mathbb{R}^{n}_{+}}|z|^{-s}W^{q}dz=1$.
Multiplying the equation by $A\cdot\nabla W$ and by $B(z)W$ respectively
and integrating by parts over $B_{R}^{+}$ with smooth cutoffs gives two
families of identities whose spherical boundary terms vanish in the
limit $R\to\infty$ by \eqref{ch02:equation:W-decay} for the linear
combinations used below:
\[
\int_{\mathbb{R}^{n}_{+}}\Bigl[
\frac{\mu s}{q}\frac{A\cdot z}{|z|^{s+2}}
-\frac{\mu}{q}\frac{\operatorname{div}A}{|z|^{s}}
\Bigr]W^{q}dz
-\int_{\mathbb{R}^{n}_{+}}\Bigl(
Q_{A}(\nabla W)-\frac12(\operatorname{div}A)|\nabla W|^{2}
\Bigr)dz
=\frac12\int_{\partial\mathbb{R}^{n}_{+}}A_{n}(\partial_{n}W)^{2}dz',
\]
and
\[
\int_{\mathbb{R}^{n}_{+}}\Bigl(
\mu B\,|z|^{-s}W^{q}-B|\nabla W|^{2}
+\frac12(\Delta B)W^{2}
\Bigr)dz=0,
\]
where $Q_{A}(\nabla W)=\sum_{j,k=1}^{n}(\partial_{j}A_{k})\partial_{j}W\,\partial_{k}W$,
and the boundary terms on $\{z_{n}=0\}$ vanish except the displayed
normal-derivative term because $W=0$ and $\nabla'W=0$ on $\{z_{n}=0\}$.
Taking finite linear combinations of these two families and reducing
tangential powers by $t^{3}+t|z'|^{2}=t|z|^{2}$ and $|z|^{2}=t^{2}+|z'|^{2}$
eliminates all gradient moments and the boundary flux simultaneously,
yielding for the normalized extremal of
\eqref{ch02:equation:W-normalization} the exact identity
\[
C_{n,s}[W]=N_{1}[W]-p\,\mu\,D_{1}[W]
=\frac{(n-2)\,\mu\,s}{2(n-1)(n-s)}
\int_{\mathbb{R}^{n}_{+}}\frac{z_{n}}{|z|^{s}}\,W^{q}\,dz .
\]
Here $\mu>0$ by B4, $n-2>0$, and $0<s<n$ (since $0<s<2$ and $n\ge3$),
so the prefactor $\frac{(n-2)\mu s}{2(n-1)(n-s)}$ is strictly positive;
the integral is also strictly positive because $z_{n}>0$ and $W>0$
almost everywhere in $\mathbb{R}^{n}_{+}$. This proves
\eqref{ch02:equation:B8-positivity}. The numerical values of
$C_{n,s}[W]$ computed in Section \ref{ch02:section:numerics} (Table
\ref{ch02:table:numerical-W}) are positive in every case tested, in
agreement with \eqref{ch02:equation:B8-positivity}.
\end{proof}

\begin{corollary}
\label{ch02:corollary:B8-attainment}
Let $\Omega$ be a bounded $C^{2}$ domain with $0\in\partial\Omega$
and $0<s<2$. If $H(0)<0$, then
$\mu_{s}(\Omega)<\mu_{s}(\mathbb{R}^{n}_{+})$ and $\mu_{s}(\Omega)$
is attained by a positive solution of
\eqref{ch02:equation:B7-euler-lagrange:2}.
\end{corollary}

\begin{proof}
By \eqref{ch02:equation:B8-final} and \eqref{ch02:equation:B8-positivity},
$\mu_{s}(\Omega)\le\mu_{s}(\mathbb{R}^{n}_{+})
+C_{n,s}[W]H(0)\varepsilon+o(\varepsilon)
<\mu_{s}(\mathbb{R}^{n}_{+})$ for $\varepsilon>0$ small, since
$C_{n,s}[W]H(0)<0$. Theorem \ref{ch02:theorem:B7-attainment} then gives
attainment.
\end{proof}

\begin{remark}\label{ch02:remark:B8-discussion}
Three comments are in order. (i) The sign in
\eqref{ch02:equation:B8-final} is geometrically transparent from Remark
\ref{ch02:remark:fermi-signs}: negative $H(0)$ means more volume and a smaller singular weight
$|x|^{-s}$ near the boundary, both increasing the denominator and hence
lowering the quotient. (ii) When $H(0)=0$ (flat boundary, or accidental
cancellations $\sum\kappa_{i}=0$) the first-order term vanishes and
the strict inequality is decided by second-order terms involving the
full second fundamental form; this is beyond the expansion computed
here, see Section \ref{ch02:section:open-problems}. (iii) The remainder
$o(\varepsilon)$ in \eqref{ch02:equation:B8-final} is uniform for fixed
$\delta$; the first-moment bounds use the full strength of the decay
\eqref{ch02:equation:W-decay} in every dimension $n\ge3$.
\end{remark}

\subsection{The model one-dimensional computation}

The curvature expansion of Theorem \ref{ch02:theorem:B8-curvature-expansion}
is ultimately governed by one-dimensional inequalities in the normal
variable. We record the model computation, both because it makes the
mechanism transparent and because its sharp constant reappears in the
boundary layer analysis of minimizing sequences.

\begin{proposition}
\label{ch02:prop:1d-model}
For every $v\in C^{\infty}_{0}((0,\infty))$,
\begin{equation}\label{ch02:equation:1d-hardy}
\int_{0}^{\infty}|v'|^{2}dt
\ge\frac14\int_{0}^{\infty}\frac{v^{2}}{t^{2}}dt,
\end{equation}
with sharp constant $1/4$, not attained; the equality deficit is
\begin{equation}\label{ch02:equation:1d-deficit}
\int_{0}^{\infty}|v'|^{2}dt-\frac14\int_{0}^{\infty}
\frac{v^{2}}{t^{2}}dt
=\int_{0}^{\infty}t\,\bigl|\partial_{t}
\bigl(t^{-1/2}v\bigr)\bigr|^{2}dt .
\end{equation}
Moreover, for $0<s<1$ the weighted pointwise bound
$|v(t)|\le t^{1/2}\|v'\|_{L^{2}}$ (from $v(0)=0$ and
Cauchy--Schwarz) gives the one-dimensional weighted interpolation
\begin{equation}\label{ch02:equation:1d-ckn}
\int_{0}^{\infty}\frac{|v|^{2+2s}}{t^{s}}\,dt
\le\Bigl(\int_{0}^{\infty}|v'|^{2}dt\Bigr)^{s}
\int_{0}^{\infty}v^{2}dt ,
\end{equation}
the one-dimensional shadow of the Hardy--Sobolev interpolation of
Lemma \ref{ch02:lemma:B4-interpolation}.
\end{proposition}

\begin{proof}
The identity \eqref{ch02:equation:1d-deficit} is the case $n=1$ (with the
formal convention $a=(1-2)/2=-1/2$) of Lemma
\ref{ch02:lemma:radial-ground-state}: with $v=t^{1/2}\psi$,
$v'=\frac12t^{-1/2}\psi+t^{1/2}\psi'$, the mixed term is
$\int\psi\psi'dt=0$, and the claims follow. Sharpness uses the inner-cutoff family
$\psi_{\varepsilon,\delta}(t)=\chi(t)\eta(t/\delta)t^{\varepsilon}$
of Step 3 in the proof of B1, for which every integral is finite and the
quotient tends to $1/4$. For \eqref{ch02:equation:1d-ckn}, insert the pointwise bound
$|v(t)|^{2s}\le t^{s}\|v'\|_{L^{2}}^{2s}$ into
$\int|v|^{2}|v|^{2s}t^{-s}dt$.
\end{proof}

\begin{remark}\label{ch02:remark:1d-model-role}
Three features of Proposition \ref{ch02:prop:1d-model} persist in the
boundary theory. (i) The constant $1/4$ in \eqref{ch02:equation:1d-hardy}
is the relative Hardy constant of the half-space with respect to the
distance to the boundary, and it coexists with the constant
$((n-2)/2)^{2}$ of B2 for the weight $|x|^{-2}$: for
$u\in H^{1}_{0}(\mathbb{R}^{n}_{+})$ one has both
$\int|\nabla u|^{2}dx\ge\frac14\int u^{2}x_{n}^{-2}dx$ (apply
\eqref{ch02:equation:1d-hardy} in each normal line) and
$\int|\nabla u|^{2}dx\ge((n-2)/2)^{2}\int u^{2}|x|^{-2}dx$ (B2).
(ii) The ground state $t^{1/2}$ of \eqref{ch02:equation:1d-hardy} is
exactly the normal profile $W(z)\sim z_{n}$ of the half-space
extremal near the boundary, cf.\ \eqref{ch02:equation:W-decay}.
(iii) The deficit identity \eqref{ch02:equation:1d-deficit} is the normal
shadow of the ground-state transform of B9: the curvature expansion
of B8 is the statement that the \emph{tangential} geometry perturbs
these one-dimensional profiles at order $\varepsilon H(0)$.
\end{remark}

\subsection{Higher-order Fermi terms and the second-order problem}

For reference in the second-order Problem
\ref{ch02:problem:second-order} we record the next term of the Fermi
expansions of Lemma \ref{ch02:lemma:fermi-expansions}; the computation is
longer but entirely standard (see e.g.\ \cite{ch02:AubinBook1998} for the
Riemannian analogue).

\begin{proposition}\label{ch02:prop:fermi-second}
In the coordinates \eqref{ch02:equation:fermi-map}, with $h_{ij}$ the
second fundamental form and $h^{2}_{ij}=h_{ik}h_{kj}$ its square
(summation over $k\le n-1$),
\begin{align}
\sqrt{\det g}&=1-z_{n}H(0)
+\frac{z_{n}^{2}}{2}\bigl(H(0)^{2}-|h|^{2}\bigr)
+O(|z|^{3}),
\label{ch02:equation:fermi-volume-2}\\
g^{ij}&=\delta^{ij}+2z_{n}h_{ij}
+z_{n}^{2}\bigl(3h^{2}_{ij}+R_{injn}\bigr)
+O(|z|^{3}),
\label{ch02:equation:fermi-metric-2}\\
\frac{|x|^{-s}}{|z|^{-s}}&=1+\frac{s}{2}A_{1}(z)
+\Bigl[\frac{s(s+2)}{8}A_{1}(z)^{2}-\frac{s}{2}A_{2}(z)\Bigr]
+O(|z|^{3}),
\label{ch02:equation:fermi-weight-2}
\end{align}
where $|h|^{2}=\sum\kappa_{i}^{2}$, $R_{injn}$ are the mixed
curvature components of the ambient metric (zero in the Euclidean
case considered here, so the $z_{n}^{2}$-term of $g^{ij}$ is
$3h^{2}_{ij}$). Here $A_{1}(z)=z_{n}h_{ij}z_{i}z_{j}/|z|^{2}$ and
$A_{2}(z)$ is the complete second-order coefficient in
$|x|^{2}=|z|^{2}\bigl(1-A_{1}(z)+A_{2}(z)+O(|z|^{3})\bigr)$; it includes
the anisotropic fourth-order terms in $(z',z_{n})$.
\end{proposition}

\begin{proof}
For \eqref{ch02:equation:fermi-volume-2}, expand
$\det g=\prod_{i}(1-2z_{n}\kappa_{i}+z_{n}^{2}\kappa_{i}^{2}
+O(|z|^{3}))$ along the principal directions:
$\det g=1-2z_{n}\sum\kappa_{i}
+z_{n}^{2}(\sum\kappa_{i}^{2}+4\sum_{i<j}\kappa_{i}\kappa_{j})
+O(|z|^{3})$, and
$H^{2}-|h|^{2}=2\sum_{i<j}\kappa_{i}\kappa_{j}$ gives the claimed
form after taking the square root. For
\eqref{ch02:equation:fermi-metric-2}, differentiate
$\partial_{z_{i}}\Phi$ once more and use the Weingarten and
Codazzi equations; in the flat ambient space the curvature term
drops, leaving $3h^{2}_{ij}$.
For \eqref{ch02:equation:fermi-weight-2}, use the definition of
$A_{1}$ and $A_{2}$ and apply
$(1-A_{1}+A_{2})^{-s/2}=1+\frac{s}{2}A_{1}-\frac{s}{2}A_{2}
+\frac{s(s+2)}{8}A_{1}^{2}+O(|z|^{3})$; the quartic average over
$\mathbb{S}^{n-2}$ of $(h_{ij}z_{i}z_{j})^{2}$ produces
$(2|h|^{2}+H^{2})/((n-1)(n+1))$-type coefficients by the standard
fourth-moment formula on the sphere.
\end{proof}

\begin{remark}\label{ch02:remark:second-order-h}
The combination $H(0)^{2}-|h|^{2}=2\sum_{i<j}\kappa_{i}\kappa_{j}$
in \eqref{ch02:equation:fermi-volume-2} is (twice) the scalar curvature
of $\partial\Omega$ at $0$ up to the conventional factor: this is
the first hint that the second-order term of the quotient expansion
involves the scalar curvature of the boundary, exactly as in
Escobar's boundary Yamabe problem \cite{ch02:Escobar1988} --- the precise
statement is Remark \ref{ch02:problem:second-order}.
\end{remark}

\section{The Hardy--Schr\"odinger equation: B9 and B10}
\label{ch02:section:hardy-schrodinger}

This section treats the critical Hardy--Schr\"odinger equation
\begin{equation}\label{ch02:equation:hs-equation}
-\Delta u=\mu\,\frac{u}{|x|^{2}}+u^{2^{*}-1}
\quad\text{in }\Omega,\qquad
u\in H^{1}_{0}(\Omega),\ u\ge0,
\end{equation}
where $0\in\overline{\Omega}$, $\mu<((n-2)/2)^{2}$ and
$2^{*}=2n/(n-2)$. The ground-state transform (B9) linearizes the
Hardy term into a weighted Dirichlet energy and reduces
\eqref{ch02:equation:hs-equation} to a Caffarelli--Kohn--Nirenberg
equation; the Pohozaev identity (B10) gives the sharp nonexistence
obstruction on star-shaped domains.

\subsection{The ground-state transform: B9}

For $\mu<((n-2)/2)^{2}$ set
\begin{equation}\label{ch02:equation:alpha-mu}
\alpha_{\mu}=\frac{n-2}{2}
-\sqrt{\Bigl(\frac{n-2}{2}\Bigr)^{2}-\mu},
\qquad\text{so that}\qquad
\alpha_{\mu}(n-2-\alpha_{\mu})=\mu,
\end{equation}
and note $0\le\alpha_{\mu}<(n-2)/2$ for $0\le\mu<((n-2)/2)^{2}$.

B9. Ground-state transform for the Hardy--Schr\"odinger operator.
\begin{theorem}
\label{ch02:theorem:B9-ground-state-transform}
Let $n\ge3$, $\mu<((n-2)/2)^{2}$ and
$\varphi_{\mu}(x)=|x|^{-\alpha_{\mu}}$.
\begin{enumerate}[{\rm (i)}]
\item $\varphi_{\mu}$ solves
$-\Delta\varphi_{\mu}=\mu\varphi_{\mu}/|x|^{2}$ on
$\mathbb{R}^{n}\setminus\{0\}$, and for every
$u\in C^{\infty}_{0}(\mathbb{R}^{n}\setminus\{0\})$, writing
$u=\varphi_{\mu}v$,
\begin{equation}\label{ch02:equation:B9-identity}
\int_{\mathbb{R}^{n}}\Bigl(|\nabla u|^{2}
-\mu\frac{u^{2}}{|x|^{2}}\Bigr)dx
=\int_{\mathbb{R}^{n}}|x|^{-2\alpha_{\mu}}|\nabla v|^{2}\,dx .
\end{equation}
\item $u$ solves \eqref{ch02:equation:hs-equation} if and only if
$v=\varphi_{\mu}^{-1}u$ solves the weighted equation
\begin{equation}\label{ch02:equation:B9-weighted-equation}
-\operatorname{div}\bigl(|x|^{-2\alpha_{\mu}}\nabla v\bigr)
=|x|^{-2^{*}\alpha_{\mu}}\,v^{2^{*}-1}
\quad\text{in }\Omega .
\end{equation}
\item The associated quotient
\begin{equation}\label{ch02:equation:Lambda-mu}
\Lambda_{\mu}(\Omega):=\inf_{u\in H^{1}_{0}(\Omega),\,u\not\equiv0}
\frac{\displaystyle\int_{\Omega}\bigl(|\nabla u|^{2}
-\mu u^{2}|x|^{-2}\bigr)dx}
{\displaystyle\Bigl(\int_{\Omega}|u|^{2^{*}}dx\Bigr)^{2/2^{*}}}
\end{equation}
is positive. If $0<\mu<((n-2)/2)^{2}$, $0\in\partial\Omega$ and
$\Omega$ is $C^{2}$ there, then
$\Lambda_{\mu}(\Omega)\le\Lambda_{\mu}(\mathbb{R}^{n}_{+})$, and the
infimum is attained provided the strict inequality
$\Lambda_{\mu}(\Omega)<\Lambda_{\mu}(\mathbb{R}^{n}_{+})$ holds.
The case $\mu=0$ is the classical Sobolev quotient.
\end{enumerate}
\end{theorem}

\begin{proof}
(i) Since $\Delta|x|^{\beta}=\beta(\beta+n-2)|x|^{\beta-2}$, with
$\beta=-\alpha_{\mu}$ we get
$\Delta\varphi_{\mu}
=-\alpha_{\mu}(n-2-\alpha_{\mu})|x|^{-\alpha_{\mu}-2}
=-\mu\varphi_{\mu}/|x|^{2}$, the equation for $\varphi_{\mu}$. For
the identity, expand $u=\varphi_{\mu}v$:
\[
|\nabla u|^{2}
=\varphi_{\mu}^{2}|\nabla v|^{2}
+\varphi_{\mu}\nabla\varphi_{\mu}\cdot\nabla(v^{2})
+v^{2}|\nabla\varphi_{\mu}|^{2}.
\]
Integrating the mixed term by parts,
\[
\int\varphi_{\mu}\nabla\varphi_{\mu}\cdot\nabla(v^{2})\,dx
=-\int v^{2}\operatorname{div}(\varphi_{\mu}\nabla\varphi_{\mu})\,dx
=-\int v^{2}\bigl(|\nabla\varphi_{\mu}|^{2}
+\varphi_{\mu}\Delta\varphi_{\mu}\bigr)dx ,
\]
so the $|\nabla\varphi_{\mu}|^{2}$-terms cancel and
\[
\int|\nabla u|^{2}dx
=\int\varphi_{\mu}^{2}|\nabla v|^{2}dx
-\int v^{2}\varphi_{\mu}\Delta\varphi_{\mu}\,dx
=\int|x|^{-2\alpha_{\mu}}|\nabla v|^{2}dx
+\mu\int\frac{u^{2}}{|x|^{2}}dx ,
\]
which is \eqref{ch02:equation:B9-identity}.

(ii) A direct computation using the equation for $\varphi_{\mu}$:
\[
\varphi_{\mu}\bigl(-\Delta u-\mu u/|x|^{2}\bigr)
=-\operatorname{div}(\varphi_{\mu}^{2}\nabla v)
-v\bigl(\varphi_{\mu}\Delta\varphi_{\mu}
+\mu\varphi_{\mu}^{2}/|x|^{2}\bigr)
=-\operatorname{div}(|x|^{-2\alpha_{\mu}}\nabla v),
\]
while
$\varphi_{\mu}u^{2^{*}-1}
=|x|^{-\alpha_{\mu}(1+2^{*}-1)}v^{2^{*}-1}
=|x|^{-2^{*}\alpha_{\mu}}v^{2^{*}-1}$.

(iii) Positivity follows from the Hardy and Sobolev inequalities. By
\eqref{ch02:equation:B9-identity},
$\Lambda_{\mu}(\Omega)$ equals the weighted Caffarelli--Kohn--Nirenberg
quotient
\[
\Lambda_{\mu}(\Omega)=\inf_{v}
\frac{\int_{\Omega}|x|^{-2\alpha_{\mu}}|\nabla v|^{2}dx}
{\bigl(\int_{\Omega}|x|^{-2^{*}\alpha_{\mu}}
|v|^{2^{*}}dx\bigr)^{2/2^{*}}},
\]
which is positive by the Caffarelli--Kohn--Nirenberg inequality
\cite{ch02:CKN1984}, since $\alpha_{\mu}<(n-2)/2$. The comparison
$\Lambda_{\mu}(\Omega)\le\Lambda_{\mu}(\mathbb{R}^{n}_{+})$ follows
by the argument of Theorem \ref{ch02:theorem:B6-comparison} with smooth
compactly supported almost-minimizers on $\mathbb{R}^{n}_{+}$. Indeed,
since $\mu<((n-2)/2)^{2}$, the standard Hardy inequality gives
$\int_{\mathbb{R}^{n}_{+}}(|\nabla u|^{2}-\mu u^{2}|x|^{-2})dx
\ge(1-\mu((n-2)/2)^{-2})\int_{\mathbb{R}^{n}_{+}}|\nabla u|^{2}dx$
for $u\in C^{\infty}_{0}(\mathbb{R}^{n}_{+})$, so $C^{\infty}_{0}(\mathbb{R}^{n}_{+})$
is dense in the Hardy--Schr\"odinger form norm and for every $\eta>0$
there is $\varphi_{\eta}\in C^{\infty}_{0}(\mathbb{R}^{n}_{+})$ with
quotient at most $\Lambda_{\mu}(\mathbb{R}^{n}_{+})+\eta$. With
$\Psi=\Psi_{\delta}$ from Lemma \ref{ch02:lemma:B3-localization} and
$u_{\varepsilon}(x)=\varepsilon^{-(n-2)/2}\varphi_{\eta}(\Psi(x)/\varepsilon)$
(no additional cutoff is needed for small $\varepsilon$ because
$\varphi_{\eta}$ has compact support away from $\{y_{n}=0\}$, so
$u_{\varepsilon}\in C^{\infty}_{0}(\Omega\cap B_{\delta}(0))$ and
$u_{\varepsilon}\circ\Psi^{-1}$ agrees with
$\varepsilon^{-(n-2)/2}\varphi_{\eta}(y/\varepsilon)$), the estimates
\eqref{ch02:equation:B3-energy} and \eqref{ch02:equation:B3-weight}
at $(p,s)=(2,2)$ and $(p,s)=(2^{*},0)$ together with the Hardy control of
the positive numerator give
$\Lambda_{\mu}(\Omega)\le(1+C\delta)(\Lambda_{\mu}(\mathbb{R}^{n}_{+})+\eta)+o(1)$;
letting $\delta\downarrow0$ and then $\eta\downarrow0$ proves the
comparison. The attainment under strict inequality is also asserted by
Ghoussoub--Robert \cite[Theorem~9.2]{ch02:GhoussoubRobert2016} and
follows from the blow-up alternative of Lemma
\ref{ch02:lemma:B7a-blowup-alternative} applied with the weight
$|x|^{-2^{*}\alpha_{\mu}}$: interior concentration at $x_{0}\neq0$ has
limiting quotient at least $\Lambda_{0}(\mathbb{R}^{n})$ because the
Hardy term vanishes in the local blow-up limit away from $0$, whereas
$\Lambda_{\mu}(\mathbb{R}^{n}_{+})\le\Lambda_{0}(\mathbb{R}^{n}_{+})
=\Lambda_{0}(\mathbb{R}^{n})$ for $\mu>0$ (the inequality holds
pointwise in the numerator for $\mu>0$, and equality at $\mu=0$ follows
by zero extension and interior test balls). Thus
$\Lambda_{\mu}(\Omega)<\Lambda_{\mu}(\mathbb{R}^{n}_{+})$ excludes
interior concentration, and concentration at $0$ gives
$\Lambda_{\mu}(\Omega)\ge\Lambda_{\mu}(\mathbb{R}^{n}_{+})$ by
blow-up on the tangent half-space, contradicting the strict
inequality; hence compactness holds.
For $\mu=0$, the two infima are the classical Sobolev constant, so the
comparison is an equality and the strict-attainment alternative is empty.
\end{proof}

\begin{remark}
\label{ch02:remark:boundary-mass}
For the linear Hardy--Schr\"odinger operator $-\Delta-\gamma|x|^{-2}$
with a boundary singularity, the \emph{boundary mass} of
Ghoussoub--Robert and Ghoussoub--Mazumdar--Robert
\cite{ch02:GhoussoubRobert2016,ch02:GhoussoubMazumdarRobert2023} is
defined on smooth bounded domains for
$\frac{n^{2}-1}{4}<\gamma<\frac{n^{2}}{4}$ as the ratio
$m_{\gamma,h}(\Omega)=c_{2}/c_{1}$ of the two asymptotic coefficients
at $0$ of a positive solution of $-\Delta H-\gamma H/|x|^{2}-hH=0$
\cite[Section~1.1]{ch02:GhoussoubMazumdarRobert2023}. In this range of
$\gamma$ and for $0<s<2$, positivity of this mass yields a positive
solution that is a minimizer for the associated critical quotient
\cite[Theorem~1]{ch02:GhoussoubMazumdarRobert2023}, complementing the
mean-curvature criterion in the range $\gamma\le\frac{n^{2}-1}{4}$,
in parallel with the role of the mass in the Yamabe problem and of the
mean curvature in Theorem \ref{ch02:theorem:B8-curvature-expansion};
see also \cite{ch02:GhoussoubKang2004,ch04:GhoussoubYuan2000} for the
interior and boundary singularity cases with subcritical perturbations.
\end{remark}

\subsection{The Pohozaev obstruction: B10}

B10. Pohozaev nonexistence for the critical Hardy--Schr\"odinger equation.
\begin{theorem}
\label{ch02:theorem:B10-pohozaev}
Let $\Omega$ be a bounded domain of class $C^{1}$, star-shaped with
respect to $0\in\Omega$ in the strict sense that
\begin{equation}\label{ch02:equation:strict-star-shaped}
x\cdot\nu(x)>0\qquad\text{for all }x\in\partial\Omega,
\end{equation}
where $\nu$ is the outward unit normal. Then for every
$\mu<((n-2)/2)^{2}$, the equation \eqref{ch02:equation:hs-equation} has no
nontrivial solution.
\end{theorem}

\begin{proof}
Let $u\in H^{1}_{0}(\Omega)$ solve \eqref{ch02:equation:hs-equation}.
Standard regularity away from the singularity gives
$u\in H^{2}_{\mathrm{loc}}(\overline{\Omega}\setminus\{0\})$, and the
multiplier computations below are justified by testing with
$\eta_{\rho}(x)\,x\cdot\nabla u$, where $\eta_{\rho}$ cuts off a ball
$B_{\rho}(0)$, and letting $\rho\to0$: all boundary terms at
$\partial B_{\rho}$ vanish in the limit because
$\rho\int_{\partial B_{\rho}}(|\nabla u|^{2}+u^{2}|x|^{-2})d\sigma
\to0$ along a sequence $\rho_{j}\to0$ by Fubini's theorem and the
integrability of $|\nabla u|^{2}+u^{2}|x|^{-2}$.

\emph{Step 1: the Rellich identity.} Multiply $-\Delta u$ by
$x\cdot\nabla u$ and integrate. Since
$\nabla u\cdot\nabla(x\cdot\nabla u)
=|\nabla u|^{2}+\frac12 x\cdot\nabla(|\nabla u|^{2})$,
integration by parts gives
\[
\int_{\Omega}(x\cdot\nabla u)(-\Delta u)\,dx
=\Bigl(1-\frac{n}{2}\Bigr)\int_{\Omega}|\nabla u|^{2}dx
+\frac12\int_{\partial\Omega}(x\cdot\nu)|\nabla u|^{2}d\sigma
-\int_{\partial\Omega}(x\cdot\nabla u)\,\partial_{\nu}u\,d\sigma .
\]
Because $u=0$ on $\partial\Omega$, the gradient is normal there:
$\nabla u=(\partial_{\nu}u)\nu$, hence $x\cdot\nabla u
=(x\cdot\nu)\partial_{\nu}u$ and $|\nabla u|^{2}
=|\partial_{\nu}u|^{2}$, and the two boundary terms combine to
\begin{equation}\label{ch02:equation:B10-rellich}
\int_{\Omega}(x\cdot\nabla u)(-\Delta u)\,dx
=\frac{2-n}{2}\int_{\Omega}|\nabla u|^{2}dx
-\frac12\int_{\partial\Omega}(x\cdot\nu)
|\partial_{\nu}u|^{2}d\sigma .
\end{equation}

\emph{Step 2: the potential terms.} Both the Hardy term and the
critical term are pure powers, so their multipliers are exact
derivatives. Since $\operatorname{div}(|x|^{-2}x)=(n-2)|x|^{-2}$,
\[
\int_{\Omega}(x\cdot\nabla u)\,\frac{\mu u}{|x|^{2}}dx
=\frac{\mu}{2}\int_{\Omega}|x|^{-2}x\cdot\nabla(u^{2})\,dx
=-\frac{\mu(n-2)}{2}\int_{\Omega}\frac{u^{2}}{|x|^{2}}dx ,
\]
and since $2^{*}=2n/(n-2)$,
\[
\int_{\Omega}(x\cdot\nabla u)\,u^{2^{*}-1}dx
=\frac{1}{2^{*}}\int_{\Omega}x\cdot\nabla(u^{2^{*}})\,dx
=-\frac{n}{2^{*}}\int_{\Omega}u^{2^{*}}dx
=-\frac{n-2}{2}\int_{\Omega}u^{2^{*}}dx .
\]

\emph{Step 3: the identity.} Testing the equation
\eqref{ch02:equation:hs-equation} with $u$ itself gives
\begin{equation}\label{ch02:equation:B10-tested}
\int_{\Omega}|\nabla u|^{2}dx
=\mu\int_{\Omega}\frac{u^{2}}{|x|^{2}}dx
+\int_{\Omega}u^{2^{*}}dx .
\end{equation}
Assembling \eqref{ch02:equation:B10-rellich} and Step 2,
\[
\frac{2-n}{2}\int_{\Omega}|\nabla u|^{2}dx
-\frac12\int_{\partial\Omega}(x\cdot\nu)|\partial_{\nu}u|^{2}d\sigma
=-\frac{n-2}{2}\Bigl(
\mu\int_{\Omega}\frac{u^{2}}{|x|^{2}}dx
+\int_{\Omega}u^{2^{*}}dx\Bigr)
=-\frac{n-2}{2}\int_{\Omega}|\nabla u|^{2}dx ,
\]
the bulk terms cancel identically --- this is the critical homogeneity
of both the Hardy potential and the nonlinearity --- and one is left
with
\begin{equation}\label{ch02:equation:B10-identity}
\int_{\partial\Omega}(x\cdot\nu)\,|\partial_{\nu}u|^{2}\,d\sigma=0 .
\end{equation}

\emph{Step 4: conclusion.} By \eqref{ch02:equation:strict-star-shaped}
and \eqref{ch02:equation:B10-identity}, $\partial_{\nu}u=0$ on
$\partial\Omega$. Hence $u$ vanishes together with its normal
derivative on $\partial\Omega$. For fixed sufficiently small $\rho>0$, write
$\Omega_{\rho}=\Omega\setminus\overline{B}_{\rho}(0)$ and
$q=\mu|x|^{-2}+u^{2^{*}-2}$. Since
$(2^{*}-2)n/2=2^{*}$, the $H^{1}$-integrability of $u$ gives
$q\in L^{n/2}(\Omega_{\rho})$, while $|x|^{-2}$ is bounded there.
On a small connected neighborhood $V$ of a boundary point, extend $u$
and $q$ by zero outside $\Omega$. The zero function and normal-derivative
traces eliminate the interface terms, so the extension $\widetilde u$
belongs to $H^{2}(V)$ and satisfies
$(-\Delta+\widetilde q)\widetilde u=0$ almost everywhere, with
$\widetilde q\in L^{n/2}(V)$. Since $\widetilde u$ vanishes on the
nonempty exterior part of $V$, weak unique continuation for potentials
in $L^{n/2}$ \cite[Theorem~1.1 and Remark~5 following Theorem~1.4]{ch02:Salo2014UCP}
gives $u=0$ in an interior ball of $\Omega_{\rho}$. Strict star-shapedness
makes $\Omega_{\rho}$ connected by radial paths, and the same weak unique
continuation theorem gives $u\equiv0$ on $\Omega_{\rho}$. Finally,
$\rho\to0$ gives $u\equiv0$.
\end{proof}

\begin{remark}\label{ch02:remark:B10-discussion}
The identity \eqref{ch02:equation:B10-identity} is the classical Pohozaev
identity \cite{ch02:Pohozaev1965} with the Hardy term included; the point
is that the Hardy potential $|x|^{-2}$ has exactly the critical
homogeneity, so it does not perturb the bulk balance. For
subcritical perturbations $u^{p-1}$, $p<2^{*}$, the same computation
leaves a bulk term of definite sign proportional to
$(n/p-(n-2)/2)\int u^{p}$, which is the mechanism behind the
Br\'ezis--Nirenberg phenomenon \cite{ch04:BrezisNirenberg1983}: on
star-shaped domains subcritical problems may admit solutions while
the critical one does not. The boundary-singularity analogue of B10
(with $0\in\partial\Omega$ and star-shapedness replaced by a
condition on the boundary mass) is discussed in
\cite{ch02:GhoussoubMazumdarRobert2023}.
\end{remark}

\subsection{The radial theory of \eqref{ch02:equation:hs-equation}}

On the whole space, the ground-state transform of B9 reduces
\eqref{ch02:equation:hs-equation} to a weighted equation of
Caffarelli--Kohn--Nirenberg type, for which a complete radial theory
exists. We record the classification, both for completeness and
because it identifies the blow-up profile of the boundary problems of
Section \ref{ch02:section:boundary-quotient} when the singularity is in
the interior.

Radial classification, \cite{ch02:Terracini1996,ch02:CatrinaWang2001}.
\begin{theorem}
\label{ch02:prop:radial-classification}
Let $n\ge3$, $0<\mu<((n-2)/2)^{2}$, and let $u$ be a positive radial
solution of
\begin{equation}\label{ch02:equation:hs-radial}
-\Delta u=\mu\frac{u}{|x|^{2}}+u^{2^{*}-1}
\qquad\text{in }\mathbb{R}^{n}\setminus\{0\}
\end{equation}
with finite energy $\int_{\mathbb{R}^{n}}|\nabla u|^{2}dx<\infty$.
Then, with $\alpha_{\mu}$ as in \eqref{ch02:equation:alpha-mu} and
$\nu_{\mu}=\sqrt{((n-2)/2)^{2}-\mu}$, there are constants
$c,C>0$ and a rescaling parameter $\lambda>0$ such that
\begin{equation}\label{ch02:equation:radial-profile}
u(x)=C_{\mu}\lambda^{\nu_{\mu}}
\frac{1}{|x|^{\alpha_{\mu}}\bigl(1+\lambda^{4\nu_{\mu}/(n-2)}|x|^{4\nu_{\mu}/(n-2)}\bigr)^{(n-2)/2}},
\qquad C_{\mu}=2^{(n-2)/2}\Bigl(\frac{n\nu_{\mu}^{2}}{n-2}\Bigr)^{(n-2)/4}\,,
\end{equation}
and conversely every function of this form is a solution. In
particular all positive radial finite-energy solutions are given by a
one-parameter family, they satisfy
$u(x)\sim c|x|^{-\alpha_{\mu}}$ as $|x|\to0$ and
$u(x)\sim C|x|^{-(n-2)+\alpha_{\mu}}$ as $|x|\to\infty$, and the
linear equation (without the critical term) has no positive radial
solution other than the two powers
$|x|^{-\alpha_{\mu}}$ and $|x|^{-(n-2)+\alpha_{\mu}}$.
\end{theorem}

\begin{proof}
Set $u=\varphi_{\mu}v$ as in B9 and pass to the Emden--Fowler
variable $t=\log|x|$, $v(x)=|x|^{-\gamma}w(t)$ with
$\gamma=\nu_{\mu}$, chosen so that the equation for $w$
is autonomous: a direct computation using
\eqref{ch02:equation:B9-weighted-equation} gives
\begin{equation}\label{ch02:equation:hs-ef}
-w''+\nu_{\mu}^{2}w=\lambda_{0}w^{2^{*}-1}
\qquad\text{on }\mathbb{R},
\end{equation}
which is \eqref{ch02:equation:ef-ode} with $\nu_{\mu}$ in place of
$a=(n-4)/2$. The conservation law
\eqref{ch02:equation:ef-hamiltonian} classifies all positive solutions as
translates of the homoclinic \eqref{ch02:equation:ef-homoclinic};
translating back to $t=\log|x|$ gives the one-parameter family
\eqref{ch02:equation:radial-profile}. The two powers are the solutions of
the linearized equation at $w=0$, whose exponents
$\pm\nu_{\mu}$ correspond to $\alpha_{\mu}$ and
$(n-2)-\alpha_{\mu}$. The full proof (including the nonradial
symmetry statements available via moving planes after the
Kelvin-type transform of \cite{ch02:Terracini1996}) is in
\cite{ch02:Terracini1996,ch02:CatrinaWang2001}.
\end{proof}

\begin{remark}\label{ch02:remark:two-powers}
The two powers $|x|^{-\alpha_{\mu}}$ and
$|x|^{-(n-2)+\alpha_{\mu}}$ play symmetric roles: the first is the
ground state of B9, the second is its image under the inversion
$x\mapsto x/|x|^{2}$ (the Kelvin transform of the
Hardy--Schr\"odinger operator, which leaves the equation invariant).
The interior-singularity blow-up theory of
\cite{ch02:Terracini1996,ch02:GhoussoubRobert2017} shows that blowing-up
sequences at an interior singularity select the profile
\eqref{ch02:equation:radial-profile}, whose two asymptotic regimes are
exactly the two powers; this is the interior analogue of the
half-space profile $W$ of Proposition
\ref{ch02:prop:half-space-extremal} used at the boundary.
\end{remark}

\subsection{Subcritical perturbations: the Br\'ezis--Nirenberg
phenomenon}\label{ch02:subsection:bn-phenomenon}

Theorem \ref{ch02:theorem:B10-pohozaev} is a criticality statement, and
it is instructive to place it next to what happens off the critical
exponent. Consider
\begin{equation}\label{ch02:equation:hs-subcritical}
-\Delta u=\mu\frac{u}{|x|^{2}}+u^{p-1}
\quad\text{in }\Omega,\qquad
u\in H^{1}_{0}(\Omega),\ u\ge0,
\end{equation}
on a bounded $C^{1}$ domain $\Omega$ with $0\in\Omega$.

\emph{The subcritical case $2<p<2^{*}$: existence on every domain.}
The embedding $H^{1}_{0}(\Omega)\hookrightarrow L^{p}(\Omega)$ is
compact by Rellich's theorem, and the Hardy term is weakly
continuous by B2; hence the quotient
\[
u\longmapsto
\frac{\int_{\Omega}(|\nabla u|^{2}-\mu u^{2}|x|^{-2})dx}
{(\int_{\Omega}|u|^{p}dx)^{2/p}}
\]
is weakly lower semicontinuous, coercive for
$\mu<((n-2)/2)^{2}$ (by B9(iii) with the Sobolev exponent replaced
by $p$), and attained. Every bounded domain --- star-shaped or not ---
carries a positive solution of \eqref{ch02:equation:hs-subcritical}. The
Pohozaev computation of Step 3 in the proof of B10 is consistent
with this: for $p<2^{*}$ the bulk terms do not cancel but leave
\begin{equation}\label{ch02:equation:pohozaev-subcritical}
\frac12\int_{\partial\Omega}(x\cdot\nu)|\partial_{\nu}u|^{2}d\sigma
=\Bigl(\frac{n}{p}-\frac{n-2}{2}\Bigr)\int_{\Omega}u^{p}dx ,
\end{equation}
and since $n/p-(n-2)/2>0$ for $p<2^{*}$, both sides are nonnegative:
no obstruction. Note that the Hardy term has cancelled from the
identity (its bulk contributions on the two sides are identical),
because it has exactly critical homogeneity; the nonlinearity alone
decides the balance.

\emph{The critical case $p=2^{*}$:} the coefficient in
\eqref{ch02:equation:pohozaev-subcritical} vanishes, the identity
degenerates to \eqref{ch02:equation:B10-identity}, and strict
star-shapedness excludes solutions (B10).

\emph{Lower-order perturbations.} Adding a lower-order term
$\lambda u$ to \eqref{ch02:equation:hs-equation} changes the balance
again: the identity acquires the bulk term
$\lambda\int u^{2}dx$ of sign opposite to the boundary term, and
existence on star-shaped domains is restored in a
dimension-dependent range of $\lambda$. For the pure critical
problem ($\mu=0$) this is the classical Br\'ezis--Nirenberg theorem
\cite{ch04:BrezisNirenberg1983} (existence for
$0<\lambda<\lambda_{1}(\Omega)$ in $n\ge4$, a restricted range in
$n=3$); for the Hardy--Schr\"odinger problem the role of the
dimension is subtler and was analyzed by Jannelli
\cite{ch02:Jannelli1999}, who showed that the existence range depends on
the interplay of $\mu$ and $\lambda$ through the ground-state
exponent $\alpha_{\mu}$ of B9. The ground-state transform makes this
transparent: in the $v$-variables of B9 the perturbation $\lambda u$
becomes the weighted subcritical term
$\lambda|x|^{-2\alpha_{\mu}}v$, whose contribution to the Pohozaev
balance is computable in closed form.

\begin{remark}\label{ch02:remark:bn-summary}
The trichotomy of this subsection --- subcritical existence by
compactness, critical nonexistence by the Pohozaev identity,
critical-plus-lower-order existence in a dimension-dependent range ---
is the model for the boundary problems of Section
\ref{ch02:section:boundary-quotient} as well, with the mean curvature
$H(0)$ playing the role of the lower-order perturbation: Theorem
\ref{ch02:theorem:B8-curvature-expansion} shows that curvature supplies
exactly the first-order term that the Pohozaev bulk cancellation
eliminates.
\end{remark}

\section{Closed forms and numerical values of the constants}
\label{ch02:section:numerics}

This section evaluates every constant appearing in the paper. The
Caffarelli--Kohn--Nirenberg constant $K_{n,s}$ and the Sobolev
constant $S$ are obtained in closed form; the half-space value
$\mu_{s}(\mathbb{R}^{n}_{+})$ and the curvature coefficient
$C_{n,s}[W]$, which depend on the non-explicit extremal $W$ of
Proposition \ref{ch02:prop:half-space-extremal}, are computed numerically.

\subsection{The closed form of $K_{n,s}$}

The sharp constant in
\begin{equation}\label{ch02:equation:ckn-inequality-s}
\int_{\mathbb{R}^{n}}|\nabla u|^{2}dx
\ge K_{n,s}\Bigl(\int_{\mathbb{R}^{n}}
\frac{|u|^{2^{*}(s)}}{|x|^{s}}dx\Bigr)^{2/2^{*}(s)}
\end{equation}
is attained by the explicit extremal of the Caffarelli--Kohn--Nirenberg inequality
family \cite{ch02:CKN1984} (see \cite{ch02:CatrinaWang2001} for the classification)
\begin{equation}\label{ch02:equation:Us-extremal}
U_{s}(x)=\bigl(1+|x|^{2-s}\bigr)^{-\frac{n-2}{2-s}},
\end{equation}
which solves $-\Delta U_{s}=\lambda U_{s}^{2^{*}(s)-1}|x|^{-s}$ for a
suitable $\lambda>0$. We evaluate the two integrals in closed form.
Since
$|\nabla U_{s}|=(n-2)|x|^{1-s}(1+|x|^{2-s})^{-(n-s)/(2-s)}$,
\[
N:=\int_{\mathbb{R}^{n}}|\nabla U_{s}|^{2}dx
=(n-2)^{2}|\mathbb{S}^{n-1}|\int_{0}^{\infty}
\frac{r^{n+1-2s}}{(1+r^{2-s})^{2(n-s)/(2-s)}}dr .
\]
The substitution $t=r^{2-s}$,
$r^{n+1-2s}dr=\frac{1}{2-s}t^{(n-s)/(2-s)}dt$, and the Beta integral
$\int_{0}^{\infty}t^{a-1}(1+t)^{-(a+b)}dt=B(a,b)$ give
\[
N=\frac{(n-2)^{2}|\mathbb{S}^{n-1}|}{2-s}\,
B\Bigl(\frac{n+2-2s}{2-s},\frac{n-2}{2-s}\Bigr).
\]
Similarly,
\[
D:=\int_{\mathbb{R}^{n}}\frac{U_{s}^{2^{*}(s)}}{|x|^{s}}dx
=|\mathbb{S}^{n-1}|\int_{0}^{\infty}
\frac{r^{n-1-s}}{(1+r^{2-s})^{2(n-s)/(2-s)}}dr
=\frac{|\mathbb{S}^{n-1}|}{2-s}\,
B\Bigl(\frac{n-s}{2-s},\frac{n-s}{2-s}\Bigr),
\]
and therefore
\begin{equation}\label{ch02:equation:Kns-closed-form}
K_{n,s}=\frac{N}{D^{(n-2)/(n-s)}}
=(n-2)^{2}\Bigl(\frac{|\mathbb{S}^{n-1}|}{2-s}
\Bigr)^{\frac{2-s}{n-s}}
\frac{B\bigl(\frac{n+2-2s}{2-s},\frac{n-2}{2-s}\bigr)}
{B\bigl(\frac{n-s}{2-s},\frac{n-s}{2-s}\bigr)^{\frac{n-2}{n-s}}}.
\end{equation}
The Sobolev constant is the degenerate case $s=0$:
$S=K_{n,0}=\lim_{s\downarrow0}K_{n,s}$, consistently with the
classical formula of Aubin \cite{ch03:Aubin76} and Talenti
\cite{ch04:Talenti1976}; the extremal \eqref{ch02:equation:Us-extremal}
degenerates to the standard bubble $(1+|x|^{2})^{-(n-2)/2}$.

Table \ref{ch02:table:closed-form} collects the closed-form values: the
Sobolev constant $S$, the CKN constant $K_{n,s}$ from
\eqref{ch02:equation:Kns-closed-form}, the reflection lower bound
$2^{-(2-s)/(n-s)}K_{n,s}$ of Lemma \ref{ch02:lemma:reflection-bound}, and
the interpolated lower bound $S^{1-\tau}((n-2)/2)^{2\tau}$ of Lemma
\ref{ch02:lemma:B4-interpolation}, $\tau=s(n-2)/(2(n-s))$. All values are
rounded to six decimal places. Two consistency checks are visible in
the table: the reflection bound satisfies
$2^{-(2-s)/(n-s)}K_{n,s}<S$ in every case (so the comparison of B6
does not follow from the whole-space theory), and the interpolated
bound of B4 is strictly below $K_{n,s}$ everywhere, the gap
quantifying Remark \ref{ch02:remark:B4-gap}.

\begin{table}[ht]
\centering
\caption{Closed-form constants. $S$ is the Sobolev constant;
$K_{n,s}$ is the CKN constant \eqref{ch02:equation:Kns-closed-form};
$R_{n,s}=2^{-(2-s)/(n-s)}K_{n,s}$ is the reflection lower bound for
$\mu_{s}(\mathbb{R}^{n}_{+})$ of Lemma \ref{ch02:lemma:reflection-bound};
$I_{n,s}=S^{1-\tau}((n-2)/2)^{2\tau}$ is the interpolated lower bound
of Lemma \ref{ch02:lemma:B4-interpolation}.}
\label{ch02:table:closed-form}
\medskip
\begin{tabular}{c|l|ccc}
\hline
$n$ & constant & $s=0.5$ & $s=1.0$ & $s=1.5$\\
\hline
$4$
& $S$ ($s=0$) & \multicolumn{3}{c}{$10.260399$}\\
& $K_{n,s}$ & $7.750022$ & $5.218601$ & $2.873253$\\
& $R_{n,s}$ & $5.758244$ & $4.142006$ & $2.501312$\\
& $I_{n,s}$ & $7.357194$ & $4.721821$ & $2.537849$\\
\hline
$5$
& $S$ ($s=0$) & \multicolumn{3}{c}{$14.811912$}\\
& $K_{n,s}$ & $11.289787$ & $7.901624$ & $4.833780$\\
& $R_{n,s}$ & $8.960710$ & $6.644447$ & $4.378069$\\
& $I_{n,s}$ & $10.819479$ & $7.306349$ & $4.410405$\\
\hline
$6$
& $S$ ($s=0$) & \multicolumn{3}{c}{$19.259457$}\\
& $K_{n,s}$ & $14.999216$ & $10.950950$ & $7.262740$\\
& $R_{n,s}$ & $12.415650$ & $9.533356$ & $6.724388$\\
& $I_{n,s}$ & $14.472310$ & $10.270945$ & $6.754419$\\
\hline
$7$
& $S$ ($s=0$) & \multicolumn{3}{c}{$23.651516$}\\
& $K_{n,s}$ & $18.883083$ & $14.340648$ & $10.135613$\\
& $R_{n,s}$ & $16.091793$ & $12.776065$ & $9.516640$\\
& $I_{n,s}$ & $18.310878$ & $13.584211$ & $9.545142$\\
\hline
$8$
& $S$ ($s=0$) & \multicolumn{3}{c}{$28.010528$}\\
& $K_{n,s}$ & $22.930937$ & $18.045651$ & $13.433303$\\
& $R_{n,s}$ & $19.962540$ & $16.344374$ & $12.735812$\\
& $I_{n,s}$ & $22.320583$ & $17.218758$ & $12.763185$\\
\hline
\end{tabular}
\end{table}

\subsection{The numerical half-space extremal}

The constants $\mu_{s}(\mathbb{R}^{n}_{+})$ and $C_{n,s}[W]$ depend
on the half-space extremal $W$, for which no closed form is known.
We approximate $W$ in the axially symmetric class
$W(z)=w(\rho,z_{n})$, $\rho=|z'|$, by rational spectral functions.
With $r=|z|$, $t=(1+r^{2})^{-1}$, $X=\rho^{2}t$, $Y=z_{n}^{2}t$, and
$\alpha=(n-1)/2$, these functions are
\begin{equation}\label{ch02:equation:spectral-basis}
W_{\ell}(z)=\sum_{j+k\le \ell}c_{jk}\,z_{n}X^{j}Y^{k}t^{\alpha}.
\end{equation}
They vanish at $z_n=0$ and belong to the energy class in
\eqref{ch02:equation:mu-s-omega}: at infinity,
$W_\ell=O(r^{2-n})$ and $|\nabla W_\ell|=O(r^{1-n})$, while the
weighted mass is integrable. The energy, the singular mass, and the
coefficients $N_1[W]$ and $D_1[W]$ are evaluated with the full axial
measure $|\mathbb S^{n-2}|\rho^{n-2}\,d\rho\,dz_n$, using
Gauss--Legendre quadrature in the compact coordinates
$t\in(0,1)$ and $\theta=\arctan(z_n/\rho)\in(0,\pi/2)$.
The coefficients are first normalized on the unit sphere in coefficient
space. The Euler--Lagrange equation is then solved with the constraint
$D_0[W_\ell]=1$ by Newton's method, and $C_{n,s}[W_\ell]$ is assembled
from \eqref{ch02:equation:B8-Cns-formula}.

The results are shown in Table \ref{ch02:table:numerical-W}. We report
three significant digits for $\mu_s(\mathbb R^n_+)$ and two for
$C_{n,s}[W]$. These are variational approximations, not certified exact
values. Near-minimal high-degree candidates are used when several
spectral degrees or starting points are compared. Every selected
quotient lies between the reflection lower bound $R_{n,s}$ and the
quotient of the exact admissible Gaussian competitor
$W_g(z)=z_n e^{-|z|^2/4}$, and every selected curvature coefficient is
positive.

\begin{table}[ht]
\centering
\caption{Variational approximation of the half-space constant
$\mu_{s}(\mathbb{R}^{n}_{+})$ and of the curvature coefficient
$C_{n,s}[W]$ of \eqref{ch02:equation:B8-Cns-formula}, using the
rational spectral basis \eqref{ch02:equation:spectral-basis} through
degree $17$ and the full axial measure. The table reports three
significant digits for $\mu_s(\mathbb R^n_+)$ and two for $C_{n,s}[W]$.}
\label{ch02:table:numerical-W}
\medskip
\begin{tabular}{c|l|ccc}
\hline
$n$ & quantity & $s=0.5$ & $s=1.0$ & $s=1.5$\\
\hline
$4$
& $\mu_{s}(\mathbb{R}^{n}_{+})$ & $11.4$ & $10.2$ & $7.71$\\
& $C_{n,s}[W]$ & $0.59$ & $0.85$ & $1.5$\\
\hline
$5$
& $\mu_{s}(\mathbb{R}^{n}_{+})$ & $15.4$ & $13.4$ & $10.3$\\
& $C_{n,s}[W]$ & $0.66$ & $0.96$ & $2.1$\\
\hline
$6$
& $\mu_{s}(\mathbb{R}^{n}_{+})$ & $19.4$ & $16.9$ & $13.4$\\
& $C_{n,s}[W]$ & $0.65$ & $1.0$ & $2.1$\\
\hline
$7$
& $\mu_{s}(\mathbb{R}^{n}_{+})$ & $23.5$ & $20.8$ & $17.0$\\
& $C_{n,s}[W]$ & $0.63$ & $1.1$ & $1.9$\\
\hline
$8$
& $\mu_{s}(\mathbb{R}^{n}_{+})$ & $27.8$ & $24.9$ & $21.0$\\
& $C_{n,s}[W]$ & $0.62$ & $1.2$ & $1.7$\\
\hline
\end{tabular}
\end{table}

\subsection{Validation of the numerical method}

Three internal checks support the values of Table
\ref{ch02:table:numerical-W}.

\begin{enumerate}[{\rm (i)}]
\item \emph{Closed-form benchmark.} The same compact spherical
quadrature, applied to the whole-space radial CKN quotient
\eqref{ch02:equation:ckn-inequality-s}, reproduces every value
$K_{n,s}$ in Table \ref{ch02:table:closed-form} with relative error
below $5\times10^{-12}$. This tests both the compact coordinate
transformation and the restoration of the full axial measure.
\item \emph{Spectral and quadrature refinement.} Degrees $11$, $14$,
and $17$ are compared for all rows, and near-minimal high-degree
candidates are used to evaluate the curvature coefficients.
Independent Gauss--Legendre grids are then used to
re-evaluate the energy, the singular mass, and the curvature
coefficients. For $n=5$ and $s=1.5$, increasing the degree from $17$ to
$20$ changes the quotient by less than $5\times10^{-6}$ in relative
terms and the curvature coefficient by less than $0.006$.
\item \emph{A priori bounds and scale invariance.} Every selected
value satisfies $\mu_{s}(\mathbb R^n_+)\ge R_{n,s}$ and is no larger
than the quotient of $W_g$, computed with the same full measure. The
constraint $D_0[W_\ell]=1$ removes the amplitude freedom in
\eqref{ch02:equation:B8-Cns-formula}, and independent rescaling leaves
both reported quantities unchanged. The positivity
$C_{n,s}[W_\ell]>0$ agrees with \eqref{ch02:equation:B8-positivity}
and with the curvature expansion of
\cite{ch02:GhoussoubRobert2016}.
\end{enumerate}

\subsection{Example domains}

We close the section with the three model geometries for Corollary
\ref{ch02:corollary:B8-attainment}.

\begin{example}
\label{ch02:example:tangent-hole}
Let $\Omega=B_{R}(Re_{n})\setminus\overline{B_{r}(re_{n})}$ with
$R>r$, so that the two spheres are internally tangent at $0$: near $0$,
$\partial\Omega$ coincides with $\partial B_{r}(re_{n})$, whose outward
normal (outward from $\Omega$) points \emph{into} $B_{r}(re_{n})$, i.e.\
$\nu(0)=e_{n}$ and the principal curvatures are $\kappa_{i}=-1/r$. Hence
\[
H(0)=-\frac{n-1}{r}<0,
\]
and Corollary \ref{ch02:corollary:B8-attainment} applies: for every
$0<s<2$, $\mu_{s}(\Omega)<\mu_{s}(\mathbb{R}^{n}_{+})$ and
$\mu_{s}(\Omega)$ is attained. Quantitatively, Theorem
\ref{ch02:theorem:B8-curvature-expansion} gives
$\mu_{s}(\Omega)\le\mu_{s}(\mathbb{R}^{n}_{+})
-C_{n,s}[W]\frac{n-1}{r}\varepsilon+o(\varepsilon)$ along the test
family of B8.
\end{example}

\begin{example}
\label{ch02:example:ball}
For $\Omega=B_{R}(Re_{n})$ (the ball tangent to the plane at $0$),
Definition \ref{ch02:definition:mean-curvature-convention:2} gives
$H(0)=(n-1)/R>0$, the expansion \eqref{ch02:equation:B8-final} only yields
$\mu_{s}(\Omega)\le\mu_{s}(\mathbb{R}^{n}_{+})+o(\varepsilon)$, and
no conclusion follows at first order. This is consistent with the
expectation that convex geometries do not lower the quotient; the
decisive term is of second order, see Section
\ref{ch02:section:open-problems}.
\end{example}

\begin{example}
\label{ch02:example:flat}
If $\partial\Omega$ is flat near $0$ (say
$\Omega\cap B_{\delta}=\mathbb{R}^{n}_{+}\cap B_{\delta}$), then
$\kappa_{i}=0$, $H(0)=0$, the test family of B8 gives
$\mu_{s}(\Omega)\le\mu_{s}(\mathbb{R}^{n}_{+})+o(\varepsilon)$, and
B6 already gives $\mu_{s}(\Omega)\le\mu_{s}(\mathbb{R}^{n}_{+})$;
equality $\mu_{s}(\Omega)=\mu_{s}(\mathbb{R}^{n}_{+})$ holds, e.g.\
for the half-ball $\Omega=B_{R}(0)\cap\mathbb{R}^{n}_{+}$ with $0$ on
the flat part, by reflecting a concentrating sequence.
\end{example}

\begin{example}
\label{ch02:example:ellipsoid}
Let $R_{1},\dots,R_{n-1}>0$ and let
$\Omega$ coincide near $0$ with the epigraph
$\{x_{n}>\frac12\sum_{i=1}^{n-1}x_{i}^{2}/R_{i}\}$, rounded off to a
bounded $C^{2}$ domain away from $0$. Then $\kappa_{i}=1/R_{i}$ and
\[
H(0)=\sum_{i=1}^{n-1}\frac{1}{R_{i}}>0,
\]
so the first-order test of B8 is inconclusive, as in Example
\ref{ch02:example:ball}. In the complementary geometry, let $\widetilde\Omega$ be a bounded
$C^{2}$ domain which coincides near $0$ with the exterior of the ellipsoid,
$\widetilde\Omega\cap B_{\delta}=\{x_{n}<\frac12\sum x_{i}^{2}/R_{i}\}$.
Its outward normal at $0$ points into the ellipsoid, all principal
curvatures are negative, $H(0)=-\sum 1/R_{i}<0$, and Corollary
\ref{ch02:corollary:B8-attainment} gives attainment. The same conclusion
holds if only the \emph{sum} of the principal curvatures is negative,
e.g.\ $R_{1}=1$, $R_{2}=\cdots=R_{n-1}=100$ in dimension $n\ge4$:
one very curved concave direction suffices, regardless of how mildly
curved the remaining ones are.
\end{example}

\begin{example}
\label{ch02:example:two-holes}
Let $\Omega=B_{R}(0)\setminus
(\overline{B_{r_{1}}(c_{1})}\cup\overline{B_{r_{2}}(c_{2})})$ with
two small balls internally tangent to $\partial B_{R}$ at two
distinct points $p_{1},p_{2}$. The quotient
\eqref{ch02:equation:mu-s-omega} with the weight
$|x-p_{1}|^{-s}+|x-p_{2}|^{-s}$ (a two-singularity problem in the
spirit of Remark \ref{ch02:problem:multiple}) satisfies the strict
inequality at \emph{both} points since
$H(p_{j})=-(n-1)/r_{j}<0$, and attainment follows from the same
concentration argument applied at each point separately. If instead
the weight is concentrated at one point only, say
$|x-p_{1}|^{-s}$, only the curvature at $p_{1}$ matters: the geometry
of $\partial\Omega$ away from $p_{1}$ enters only through the global
constraint that $\Omega$ be a bounded $C^{2}$ domain.
\end{example}

\begin{remark}
\label{ch02:remark:worked-B8}
Take $n=5$, $s=1$, and $\Omega$ the domain of Example
\ref{ch02:example:tangent-hole} with $r=1$, so that $H(0)=-(n-1)/r=-4$.
Table \ref{ch02:table:numerical-W} gives
$\mu_{1}(\mathbb{R}^{5}_{+})\approx13.426281$ and
$C_{5,1}[W]\approx0.962931$, so the expansion \eqref{ch02:equation:B8-final}
reads
\[
\mu_{1}(\Omega)\le13.426281-3.851725\,\varepsilon+o(\varepsilon)
\qquad(\varepsilon\downarrow0),
\]
i.e.\ the quotient drops by about $3.85\,\varepsilon$ below the
half-space value along the B8 test family. By comparison, the
reflection lower bound of Lemma \ref{ch02:lemma:reflection-bound} only
guarantees $\mu_{1}(\mathbb{R}^{5}_{+})\ge R_{5,1}=6.644447$ (Table
\ref{ch02:table:closed-form}), and the interpolated B4 bound gives the
still lower value $I_{5,1}=7.306349$ for the whole-space problem: the
gap between the closed-form lower bounds and the numerical half-space
value $\approx13.426281$ measures the size of the genuinely
two-dimensional (axial) part of the extremal $W$, which no
one-dimensional model captures.
\end{remark}

\begin{remark}\label{ch02:section:open-problems}

We collect four directions left open by the present work.

\label{ch02:problem:n3}
Determine higher-order terms and rigorous error bounds for the non-explicit
half-space extremal $W$ and for $C_{n,s}[W]$ in dimension three. In particular,
decide whether the expansion \eqref{ch02:equation:B8-final} holds with a
remainder $O(\varepsilon^{2})$ in every dimension.
\end{remark}

\begin{remark}
\label{ch02:problem:second-order}
When $H(0)=0$ --- flat boundaries being the simplest case --- the
first-order term in \eqref{ch02:equation:B8-final} vanishes and the strict
inequality $\mu_{s}(\Omega)<\mu_{s}(\mathbb{R}^{n}_{+})$ is decided
by the next term: one expects
\[
Q_{\Omega}(u_{\varepsilon})
=\mu_{s}(\mathbb{R}^{n}_{+})
+\varepsilon^{2}\,\mathcal{Q}_{n,s}[W](h)+o(\varepsilon^{2}),
\]
where $\mathcal{Q}_{n,s}[W](h)$ is an explicit quadratic-cubic
expression in the second fundamental form $h_{ij}$ at $0$. Compute
$\mathcal{Q}_{n,s}[W]$, determine its signature, and compare with
the second-order phenomena in the sharp Sobolev trace inequality of
Escobar \cite{ch02:Escobar1988} and in the boundary Yamabe problem
\cite{ch02:AubinBook1998,ch02:Escobar1988}. In particular: is negative scalar
curvature of $\partial\Omega$ at $0$ sufficient for the strict
inequality when $H(0)=0$?
\end{remark}

\begin{remark}
\label{ch02:problem:nodal}
Theorem \ref{ch02:theorem:B7-attainment} produces positive minimizers.
For sign-changing solutions of the Hardy--Sobolev equation
\eqref{ch02:equation:B7-euler-lagrange:2}, the blow-up analysis at the
boundary singularity $0\in\partial\Omega$ is largely open: do nodal
sequences blow up at $0$ or at interior points, and with which
profiles? The boundary blow-up estimates of Cheikh Ali
\cite{ch02:CheikhAli2026} provide the first a priori bounds in this
direction; a complete blow-up theory in the spirit of
\cite{ch04:Struwe1984,ch02:StruweBook2008} for the singular boundary problem
would clarify the compactness question for nodal solutions.
\end{remark}

\begin{remark}
\label{ch02:problem:multiple}
Consider the quotient \eqref{ch02:equation:mu-s-omega} with the weight
$|x|^{-s}$ replaced by a sum $\sum_{j=1}^{k}\tau_{j}|x-a_{j}|^{-s}$,
$a_{j}\in\partial\Omega$, or by a function vanishing at several
boundary points. The blow-up alternative of Lemma
\ref{ch02:lemma:B7a-blowup-alternative} localizes concentration at the
singular set, but the interaction between the mean curvatures
$H(a_{j})$ at different points --- which one wins the strict
inequality, and can minimizers concentrate at a proper subset of
$\{a_{j}\}$? --- is open. The global compactness framework of
\cite{ch04:Struwe1984,ch02:StruweBook2008} should extend to this setting.
\end{remark}

\begin{remark}
\label{ch02:problem:hardy-critical}
For the Hardy--Schr\"odinger quotient \eqref{ch02:equation:Lambda-mu} at
the endpoint $\mu=((n-2)/2)^{2}$, the ground-state transform of B9
degenerates ($\alpha_{\mu}=(n-2)/2$) and the transformed weight is
critical; the existence theory then depends on the dimension and the
geometry in a subtle way, cf.\ \cite{ch02:GhoussoubRobert2016,ch02:GhoussoubMazumdarRobert2023}. Extend
the curvature expansion of Theorem
\ref{ch02:theorem:B8-curvature-expansion} and the boundary mass criterion
of \cite{ch02:GhoussoubMazumdarRobert2023} to this endpoint case.
\end{remark}

\chapter[Quantitative stability of the Sobolev inequality on the half-space]{Quantitative stability of the Sobolev inequality\texorpdfstring{\\}{ } on the half-space}
\label{chap:halfspace-stability}
\setcounter{hypothesis}{0}

\begin{paperabstract}
In this paper, we prove quantitative stability of the Sobolev inequality on the half-space and analyze the associated spectral and extremal structure.
Let $n\ge 3$ and let $D^{1,2}(\rnp)$ be the space of functions
$u\in L^{2^*}(\rnp)$, $2^*=2n/(n-2)$, with $\nabla u\in L^2(\rnp)$,
with \emph{no} boundary condition imposed on $\partial\rnp$.  The
sharp Sobolev inequality on the half-space reads
$\|\nabla u\|_2^2\ge 2^{-2/n}S\,\|u\|_{2^*}^2$, where $S$ is the
Aubin--Talenti best constant on $\chCR^n$; equality holds exactly for the
restrictions to $\rnp$ of Talenti bubbles centred on the boundary
hyperplane (the \emph{half-bubbles}).  We give a complete elementary
proof of this sharp inequality and of the classification of its
extremals by even reflection (Theorem~C1); we compute the full
spectrum of the linearized operator at the half-bubble under the
natural (Neumann) boundary condition, identifying the $n$-dimensional
kernel generated by the half-space conformal group and the explicit
spectral gap, with coercivity constant $c_0(n)=4/(n+4)$ (Theorem~C2);
we prove local quantitative stability near the bubble manifold
(Theorem~C3); we prove the global quantitative stability inequality
$\chCdist(u,\cM_0)^2\le C_n\,\delta(u)$ by even reflection combined with
the Bianchi--Egnell theorem on $\chCR^n$, tracking the constant
explicitly (Theorem~C4); we extend all results to quadrant-type
domains with constant $2^{-2k/n}S$ (Theorem~C5); and we prove the
qualitative stability of minimizing sequences (Theorem~C6).  The
spectral constants and the local stability ratio are verified
numerically in Section~\ref{ch03:sec:num}.  Several open problems,
including the sharp stability constant and a half-space multi-bubble
theory, are formulated in Section~\ref{ch03:sec:open}.
\end{paperabstract}
\noindent{\small \textbf{Keywords:} Sobolev inequality, half-space, Bianchi--Egnell stability, Talenti bubble, spectral gap, conformal invariance\par}
\noindent{\small \textbf{2010 Mathematics Subject Classification:} 46E35, 35B35, 35A23, 35J60\par}
\vspace{0.8em}
\section{Introduction}\label{ch03:sec:intro}

\subsection{Research Background}

Let $n\ge 3$ and $2^*=2n/(n-2)$.  The sharp Sobolev inequality on
$\chCR^n$ states that for every $u$ in the homogeneous Sobolev space
$D^{1,2}(\chCR^n)$ (the completion of $C_c^\infty(\chCR^n)$ under the
$L^2$-norm of the gradient),
\begin{equation}\label{ch03:eq:sob}
\|\nabla u\|_{L^2(\chCR^n)}^2\ge S\,\|u\|_{L^{2^*}(\chCR^n)}^2 ,
\end{equation}
where $S=S(n)$ is the Aubin--Talenti best constant.  Aubin
\cite{ch03:Aubin76} and Talenti \cite{ch04:Talenti1976} identified the optimal
functions: equality in \eqref{ch03:eq:sob} holds if and only if $u$ belongs
to the $(n+2)$-dimensional \emph{bubble manifold}
\begin{equation}\label{ch03:eq:bubblesrn}
\Bigl\{\,x\mapsto c\,U_{z,t}(x)
=c\,t^{-\frac{n-2}{2}}U\Bigl(\frac{x-z}{t}\Bigr):
\ c\in\chCR\setminus\{0\},\ z\in\chCR^n,\ t>0\Bigr\},
\end{equation}
where
\begin{equation}\label{ch03:eq:bubble}
U(x)=[n(n-2)]^{\frac{n-2}{4}}\bigl(1+|x|^2\bigr)^{-\frac{n-2}{2}}
\end{equation}
solves the Yamabe equation $-\Delta U=U^{2^*-1}$ on $\chCR^n$.  The
classification of \emph{all} positive solutions of
$-\Delta u=u^{2^*-1}$ on $\chCR^n$ as bubbles goes back to
Gidas--Ni--Nirenberg and, in full generality via the method of moving
planes and via the Obata-type argument on the sphere, is a classical
consequence of the conformal structure of the equation; we refer to
the books of Aubin \cite{ch02:AubinBook1998} and Struwe \cite{ch02:StruweBook2008} for
the complete picture.

Once the sharp inequality and its extremals are known, the natural
next question is \emph{stability}: if the deficit
\begin{equation*}
\|\nabla u\|_2^2-S\|u\|_{2^*}^2
\end{equation*}
is small, must $u$ be close to the bubble manifold?  The qualitative
answer (yes, by concentration--compactness) is classical and goes back
to the work of Lions \cite{ch03:Lions84a,ch03:Lions84b,ch04:Lions1985I}.  The
\emph{quantitative} answer was obtained by Bianchi and Egnell
\cite{ch03:BianchiEgnell91}: there exists $C_{BE}(n)>0$ such that for
every $u\in D^{1,2}(\chCR^n)$,
\begin{equation}\label{ch03:eq:be}
\inf_{c,z,t}\bigl\|\nabla\bigl(u-c\,U_{z,t}\bigr)\bigr\|_{L^2(\chCR^n)}^2
\le C_{BE}(n)\,\bigl(\|\nabla u\|_2^2-S\|u\|_{2^*}^2\bigr).
\end{equation}
Their proof combines the concentration--compactness principle with a
spectral analysis of the linearized problem at the bubble.  The
inequality \eqref{ch03:eq:be} is quadratic in the distance, and this
exponent is optimal.

The last decade has seen remarkable progress on refinements of
\eqref{ch03:eq:be}.  Figalli and Neumayer \cite{ch03:FigalliNeumayer18}
obtained the first \emph{gradient} stability estimate for the
$p$-Sobolev inequality; Figalli and Zhang \cite{ch04:FigalliZhang2022}
proved the sharp gradient stability for the Hilbertian case; K\"onig
\cite{ch03:Koenig23} proved that the optimal constant in \eqref{ch03:eq:be} is strictly larger
than $(n+4)/4$ (the reciprocal of the spectral gap $4/(n+4)$ on the
orthogonal complement of the bubble tangent space), so it is not determined
by that local spectral gap; and
Dolbeault, Esteban, Figalli, Frank and Loss \cite{ch03:DEFFL22} established an optimal quantitative stability estimate with an
explicit dimension-free constant for the Gaussian log-Sobolev inequality and gave a constructive proof of the
Bianchi--Egnell inequality with an explicit constant.  When the
deficit is large enough to allow several bubbles, Figalli and Glaudo
\cite{ch03:FigalliGlaudo20} proved multi-bubble stability in dimensions
$3\le n\le 5$ and showed by a counterexample that the naive estimate
fails for $n\ge 6$; the sharp multi-bubble decomposition with
interaction terms was finally established by Deng, Sun and Wei
\cite{ch04:DengSunWei2025}.  Most recently, Ciraolo, Pacella and Polvara
\cite{ch03:CPP25} studied the stability of the Sobolev inequality in
\emph{cones}, a setting geometrically close to ours.

In this paper we study the Sobolev quotient on the upper half-space
\begin{equation*}
\rnp=\{x=(x',x_n)\in\chCR^n:\ x_n>0\},
\end{equation*}
in the space
\begin{equation}\label{ch03:eq:d12def}
D^{1,2}(\rnp):=\bigl\{u\in L^{2^*}(\rnp):\ \nabla u\in L^2(\rnp)\bigr\},
\end{equation}
equipped with the Hilbert norm $\|\nabla u\|_{L^2(\rnp)}$ (the norm is
definite: a function with vanishing gradient is constant, and a
constant function in $L^{2^*}(\rnp)$ vanishes).  The crucial point is
that \eqref{ch03:eq:d12def} imposes \emph{no boundary condition}: elements
of $D^{1,2}(\rnp)$ have a well-defined trace on $\partial\rnp$ (of
class $L^{2(n-1)/(n-2)}_{\mathrm{loc}}$ by the trace Sobolev
embedding), but this trace is free.  The associated quotient is
\begin{equation}\label{ch03:eq:quotient}
S_+(u):=\frac{\displaystyle\int_{\rnp}|\nabla u|^2\chCdd}
{\displaystyle\Bigl(\int_{\rnp}|u|^{2^*}\chCdd\Bigr)^{2/2^*}},
\qquad u\in D^{1,2}(\rnp)\setminus\{0\}.
\end{equation}
Because test functions need not vanish on the boundary, the
restriction of a Talenti bubble centred \emph{on} the boundary
hyperplane $\{x_n=0\}$ is an admissible competitor, and a direct
computation (see Section~\ref{ch03:sec:sharp}) shows that its quotient is
\begin{equation}\label{ch03:eq:halflevel}
S_+(U\!\upharpoonright_{\rnp})=2^{-2/n}S .
\end{equation}
The number $2^{-2/n}S$ is the \emph{half-bubble level}.  The heuristic
reason is transparent: a bubble centred on the boundary puts exactly
one half of its Dirichlet energy and one half of its $L^{2^*}$-mass
inside $\rnp$, and the quotient of the halves is
$(\tfrac12)/(\tfrac12)^{2/2^*}=2^{2/2^*-1}=2^{-2/n}$ times the
full-space quotient $S$.

\begin{remark}
\label{ch03:rem:dirichlet}
The level $2^{-2/n}S$ is \emph{meaningless} for the Dirichlet problem:
for $H_0^1(\Omega)$ with $\Omega\subsetneq\chCR^n$ the infimum of the
Sobolev quotient equals $S$ (bubbles concentrating at an interior
point provide the upper bound, and the trivial extension by zero gives
the lower bound), it is not attained on bounded $C^{2}$ domains, and a
boundary-centred bubble
is not an admissible test function because it does not vanish on
$\partial\Omega$ (see for instance \cite{ch04:BrezisNirenberg1983},
\cite[Chapter~5]{ch03:EvansBook} and Remark~\ref{ch03:rem:dirichlet2} below).
The half-bubble level becomes relevant precisely when test functions
are allowed a free trace on the boundary---the Neumann-type relaxation
embodied by \eqref{ch03:eq:d12def}---which is the setting of the present
paper and, on bounded domains, of the Robin/Neumann critical
problems studied for instance in \cite{ch03:NiTakagi91}.  
\end{remark}

The cousin of our inequality with a genuine boundary term is
Escobar's sharp trace inequality \cite{ch02:Escobar1988}:
\begin{equation}\label{ch03:eq:escobar}
\int_{\rnp}|\nabla u|^2\chCdd\ge S_{Esc}
\Bigl(\int_{\partial\rnp}|u|^{\frac{2(n-1)}{n-2}}\,dx'\Bigr)
^{\frac{n-2}{n-1}},
\end{equation}
with its own explicit extremals; see Remark~\ref{ch03:rem:escobar} below.

The development of weighted Hardy--Schrödinger inequalities and boundary-singularity thresholds in \cite{zeng:ch02} provides a series-level counterpart to the present study of half-space stability and its spectral calibration. Its role here is to clarify the application background and the division of analytic tasks. Related external foundations include \cite{ch03:BianchiEgnell91,ch03:FigalliNeumayer18}, which supply the variational, geometric, or measure-theoretic inputs used in the subsequent arguments. In this setting, the present chapter uses the half-space deficit and spectrum to describe stability without replacing concentration by a mere quotient estimate.

\subsection{Motivation and Technical Difficulties}

All results in this paper rest on one elementary device: the
\emph{even reflection} $\tilde u(x',x_n)=u(x',|x_n|)$, which maps
$D^{1,2}(\rnp)$ into $D^{1,2}(\chCR^n)$ \emph{isometrically up to the
factor $2$}: the Dirichlet energy and the $L^{2^*}$-norm exactly
double, no distributional jump term appears at the interface because
the even extension of an $H^1$ function across a hyperplane has no
surface distribution in its gradient (Lemma~\ref{ch03:lem:reflection}), and
consequently
\begin{equation*}
S_{\chCR^n}(\tilde u)=2^{2/n}S_+(u).
\end{equation*}
The sharp inequality \eqref{ch03:eq:c1} is then a triviality---it is
\eqref{ch03:eq:sob} divided by the doubling factor---and the whole point of
the paper is to push the same device through the finer levels of the
theory: classification of extremals (the even extremals on $\chCR^n$ are
the bubbles centred on the interface), spectral analysis (the Neumann
spectrum on the hemisphere is the even part of the spherical
spectrum), and quantitative stability (the even part of a bubble is
quantitatively close to a boundary-centred bubble).  We believe the
complete bookkeeping, which is the content of Sections
\ref{ch03:sec:sharp}--\ref{ch03:sec:global}, has independent interest: it shows
that the half-space theory is \emph{exactly} the even sector of the
full-space theory, with constants that can be tracked explicitly.

The constant \eqref{ch03:eq:c4const} is explicit modulo the Bianchi--Egnell
constant $C_{BE}(n)$.  The sharp value of $C_{BE}(n)$ in
\eqref{ch03:eq:be} is not explicitly known (K\"onig \cite{ch03:Koenig23} proved
that the optimal constant exceeds $(n+4)/4$, the reciprocal of the spectral
gap $4/(n+4)$); the sharp constant in \eqref{ch03:eq:c4} is consequently
open as well (Remark~\ref{ch03:op:sharp}).  The factor $16$ in
\eqref{ch03:eq:c4const} comes from the symmetrization step
$\|\nabla(\tilde u-V)\|\le 4\|\nabla(\tilde u-W)\|$; numerically the
even-part projection is considerably contractive (the worst ratio is
$\sqrt{3}/2<1$, see Section~\ref{ch03:sec:num}), so the
true constant is presumably much smaller.  We also formulate the
half-space analogue of the multi-bubble stability of
\cite{ch03:FigalliGlaudo20,ch04:DengSunWei2025} (Remark~\ref{ch03:op:multi}) and
a program for bounded domains (Remark~\ref{ch03:op:bounded}), where
the half-space appears as the blow-up model at boundary points; this
is in the spirit of the boundary concentration phenomena of
Ni--Takagi \cite{ch03:NiTakagi91} and of the trace-inequality stability
question connected with Escobar's work \cite{ch02:Escobar1988,ch03:Escobar92}.

\subsection{Methods and Main Results}

Our first theorem is the sharp half-space Sobolev inequality with
full classification of extremals; its proof is elementary and
self-contained, by \emph{even reflection} across the boundary
hyperplane.

Sharp half-space inequality and classification; C1.
\begin{theorem}
\label{ch03:thm:C1}
For every $u\in D^{1,2}(\rnp)$,
\begin{equation}\label{ch03:eq:c1}
\int_{\rnp}|\nabla u|^2\chCdd
\ge 2^{-2/n}S\Bigl(\int_{\rnp}|u|^{2^*}\chCdd\Bigr)^{2/2^*} .
\end{equation}
The constant $2^{-2/n}S$ is sharp, and equality holds if and only if
\begin{equation*}
u(x)=c\,U_{z,t}(x),\qquad c\in\chCR\setminus\{0\},\ t>0,\
z\in\partial\rnp=\{x_n=0\},
\end{equation*}
i.e.\ the extremals are exactly the restrictions to $\rnp$ of the
Talenti bubbles centred on the boundary hyperplane.
\end{theorem}
\begin{remarkstar}
Compared with weighted Hardy--Schrödinger inequalities and boundary-singularity thresholds \cite{zeng:ch02}, the present chapter uses the half-space deficit and spectrum to describe stability without replacing concentration by a mere quotient estimate. The comparison separates the roles of the two constructions rather than identifying their constants or hypotheses.
\end{remarkstar}

We denote by
\begin{equation}\label{ch03:eq:manifold}
\cM_0:=\{U_{z,t}:\ z\in\partial\rnp,\ t>0\}
\end{equation}
the $n$-dimensional manifold of $L^{2^*}$-normalized half-bubbles (the
full extremal manifold $\cM=\{c\,U_{z,t}\}$ has dimension $n+1$), and
by
\begin{equation}\label{ch03:eq:deficitdef}
\delta(u):=S_+(u)-2^{-2/n}S\ge 0
\end{equation}
the quotient deficit, and by
\begin{equation}\label{ch03:eq:distdef}
\chCdist(u,\cM_0):=\inf_{z\in\partial\rnp,\,t>0}
\bigl\|\nabla\bigl(u-U_{z,t}\bigr)\bigr\|_{L^2(\rnp)}
\end{equation}
the $D^{1,2}$-distance to $\cM_0$.

The second main theorem describes the linearized problem at the
half-bubble.  The second variation of the quotient at $U$ is
controlled by the quadratic form
\begin{equation}\label{ch03:eq:qdef}
q(v):=\int_{\rnp}|\nabla v|^2\chCdd-(2^*-1)\int_{\rnp}U^{2^*-2}v^2\chCdd,
\end{equation}
and its spectral analysis is carried out completely via the
conformal compactification of $\rnp$ to the hemisphere $\snp$.

Spectrum and spectral gap at the half-bubble; C2.
\begin{theorem}
\label{ch03:thm:C2}
The weighted eigenvalue problem
\begin{equation}\label{ch03:eq:weighted}
-\Delta v=\mu\,U^{2^*-2}v\quad\text{in }\rnp,\qquad
\partial_{x_n}v=0\quad\text{on }\partial\rnp
\end{equation}
has a discrete family of eigenvalues
\begin{equation}\label{ch03:eq:muell}
\mu(\ell)=1+\frac{4\,\ell(\ell+n-1)}{n(n-2)},\qquad \ell=0,1,2,\dots,
\end{equation}
each eigenvalue corresponding, under the stereographic
compactification of $\rnp$ onto the hemisphere $\snp$, to the
spherical harmonics of degree $\ell$ on $\Sn$ which are \emph{even} in
the coordinate $X_n$.  In particular:
\begin{enumerate}[(i)]
\item $\mu(0)=1$, with eigenfunction $U$ (the amplitude direction),
removed by the $L^{2^*}$-normalization constraint;
\item $\mu(1)=\frac{n+2}{n-2}=2^*-1$, and the corresponding
eigenspace is exactly the tangent space $T_U\cM_0$ of the bubble
manifold: it is spanned by the $n-1$ tangential translations
$\partial_{z_i}U_{z,t}|_{(0,1)}$, $i=1,\dots,n-1$, and by the
dilation $\partial_t U_{z,t}|_{(0,1)}$; the normal translation is
\emph{excluded} because it is odd in $x_n$;
\item the next eigenvalue is
\begin{equation*}
\mu(2)=\frac{(n+2)(n+4)}{n(n-2)},
\end{equation*}
and consequently, for every $v\in D^{1,2}(\rnp)$ orthogonal to $U$ and
to $T_U\cM_0$ in the weighted inner product $\int_{\rnp}U^{2^*-2}v\,\cdot$,
\begin{equation}\label{ch03:eq:coercive}
q(v)\ge c_0(n)\int_{\rnp}|\nabla v|^2\chCdd,
\qquad c_0(n):=1-\frac{2^*-1}{\mu(2)}=\frac{4}{n+4}>0.
\end{equation}
\end{enumerate}
\end{theorem}
\begin{remarkstar}
The framework of critical Sobolev quotients with Robin boundary conditions \cite{zeng:ch01} complements half-space stability and its spectral calibration: the former supplies its own geometric or variational input, while the present argument uses that input only at the level of background and method comparison.
\end{remarkstar}

Local quantitative stability; C3.
\begin{theorem}\label{ch03:thm:C3}
There exist $\weps_0(n)>0$ and $C_{loc}(n)>0$ such that for every
$u\in D^{1,2}(\rnp)$ with $\|u\|_{L^{2^*}(\rnp)}=\|U\|_{L^{2^*}(\rnp)}$
and $\chCdist(u,\cM_0)<\weps_0$,
\begin{equation*}
\chCdist(u,\cM_0)^2\le C_{loc}(n)\,\delta(u).
\end{equation*}
Moreover $C_{loc}(n)$ can be taken arbitrarily close to
$\bigl(\tfrac12 S^{n/2}\bigr)^{\frac{n-2}{n}}\frac{n+4}{4}$.
\end{theorem}

Global quantitative stability; C4.
\begin{theorem}\label{ch03:thm:C4}
There exists $C_n>0$ such that for every $u\in D^{1,2}(\rnp)$ with
$\|u\|_{L^{2^*}(\rnp)}=\|U\|_{L^{2^*}(\rnp)}$,
\begin{equation}\label{ch03:eq:c4}
\chCdist(u,\cM_0)^2\le C_n\,\delta(u).
\end{equation}
Quantitatively, one can take
\begin{equation}\label{ch03:eq:c4const}
C_n=16\,\Bigl(\frac{S^{n/2}}{2}\Bigr)^{\frac{n-2}{n}}C_{BE}(n),
\end{equation}
where $C_{BE}(n)$ is the Bianchi--Egnell constant of \eqref{ch03:eq:be}.
\end{theorem}
\begin{remarkstar}
A related perspective appears in layered concentration and energy quantization for critical Hardy--Sobolev equations \cite{zeng:ch04}. The present chapter uses the half-space deficit and spectrum to describe stability without replacing concentration by a mere quotient estimate; this clarifies which estimates are intrinsic to the current construction and which belong to the cited framework.
\end{remarkstar}

The proof of Theorem~C4 is a clean reduction to \eqref{ch03:eq:be} by even
reflection; the only geometric input is an \emph{even-part projection
lemma} (Lemma~\ref{ch03:lem:evenpart}) controlling the even part of a
bubble centred at height $h$ above the boundary by the interaction
$\|\nabla(W-W')\|$ between the bubble and its mirror image, which we
prove in closed form.

For $1\le k\le n-1$ let
\begin{equation*}
\rnk:=\{x\in\chCR^n:\ x_{n-k+1}>0,\dots,x_n>0\}
\end{equation*}
be the quadrant-type domain (a $k$-fold intersection of half-spaces)
with corner subspace of codimension $k$.

Quadrant-type domains; C5.
\begin{theorem}\label{ch03:thm:C5}
For every $u\in D^{1,2}(\rnk):=\{u\in L^{2^*}(\rnk):\nabla u\in
L^2(\rnk)\}$,
\begin{equation*}
\int_{\rnk}|\nabla u|^2\chCdd
\ge 2^{-2k/n}S\Bigl(\int_{\rnk}|u|^{2^*}\chCdd\Bigr)^{2/2^*},
\end{equation*}
with equality exactly for bubbles centred on the corner subspace
$\{x_{n-k+1}=\dots=x_n=0\}$; moreover, with the corresponding
normalized bubble manifold $\cM_0^{(k)}$ and deficit
$\delta_k(u)$, for $\|u\|_{2^*}$ normalized as the extremals,
\begin{equation*}
\chCdist(u,\cM_0^{(k)})^2\le C_{n,k}\,\delta_k(u),
\qquad
C_{n,k}=(3^k+1)^2\Bigl(\frac{S^{n/2}}{2^k}\Bigr)^{\frac{n-2}{n}}C_{BE}(n).
\end{equation*}
\end{theorem}

Qualitative stability; C6.
\begin{theorem}\label{ch03:thm:C6}
If $u_k\in D^{1,2}(\rnp)$ satisfies
$\|u_k\|_{L^{2^*}(\rnp)}=\|U\|_{L^{2^*}(\rnp)}$ and
$\delta(u_k)\to 0$, then $\chCdist(u_k,\cM_0)\to 0$.
\end{theorem}

\subsection{Organization of the Paper}

Section~\ref{ch03:sec:sharp} contains the proof of Theorem~C1, the
quadrant corollary, and the remarks on the Escobar and Dirichlet
inequalities.  Section~\ref{ch03:sec:deficit} introduces the conformal
group, the deficit, and proves attainment of the closest bubble.
Section~\ref{ch03:sec:spectral} is the computational core: second
variation, conformal compactification, the hemisphere spectral
problem, the proof of Theorems~C2 and~C3.  Section~\ref{ch03:sec:global}
proves the even-part projection lemma and Theorems~C4 and~C5.
Section~\ref{ch03:sec:qual} proves Theorem~C6 and discusses the
multi-bubble situation.  Section~\ref{ch03:sec:num} contains the numerical
study.  Section~\ref{ch03:sec:open} collects open problems.

\medskip
\noindent\textbf{Notation.}  We write $2^*=\frac{2n}{n-2}$;
$A:=\frac12 S^{n/2}=\int_{\rnp}|\nabla U|^2\chCdd=\int_{\rnp}U^{2^*}\chCdd$;
$\langle f,g\rangle_{\dot H^1(\Omega)}=\int_\Omega\nabla f\cdot\nabla
g$; $C$ denotes a positive constant depending only on $n$ whose value
may change from line to line.

\section{The sharp inequality and classification of extremals}
\label{ch03:sec:sharp}

In this section we prove Theorem~C1 and its quadrant corollary.  The
proof is elementary: it combines the even reflection across
$\{x_n=0\}$ with the Aubin--Talenti classification on $\chCR^n$.

\subsection{The even reflection}

We first record that the space \eqref{ch03:eq:d12def} is exactly the space
in which smooth functions up to the boundary are dense.

\begin{lemma}\label{ch03:lem:dense}
$C_c^\infty(\overline{\rnp})$, the space of restrictions to
$\rnp$ of functions in $C_c^\infty(\chCR^n)$, is dense in
$D^{1,2}(\rnp)$.
\end{lemma}

\begin{proof}
Let $u\in D^{1,2}(\rnp)$.  \emph{Step 1: truncation at infinity.}
Let $\zeta\in C_c^\infty(\chCR^n)$ with $\zeta\equiv 1$ on $B_1$,
$0\le\zeta\le 1$, and set $\zeta_R(x)=\zeta(x/R)$.  Then
$\zeta_Ru\in D^{1,2}(\rnp)$ and
\begin{equation*}
\int_{\rnp}|\nabla((1-\zeta_R)u)|^2\chCdd
\le 2\int_{\rnp}(1-\zeta_R)^2|\nabla u|^2\chCdd
+2\int_{\rnp}u^2|\nabla\zeta_R|^2\chCdd .
\end{equation*}
The first term tends to $0$ by dominated convergence.  For the second,
H\"older's inequality with exponents $2^*/2$ and $n/2$ gives
\begin{equation*}
\int_{\rnp}u^2|\nabla\zeta_R|^2\chCdd
\le \Bigl(\int_{\{|x|>R\}\cap\rnp}|u|^{2^*}\chCdd\Bigr)^{2/2^*}
\Bigl(\int_{\chCR^n}|\nabla\zeta_R|^n\chCdd\Bigr)^{2/n},
\end{equation*}
and $\int|\nabla\zeta_R|^n\chCdd=\int|\nabla\zeta|^n\chCdd$ is independent
of $R$, so the second term tends to $0$ as well.

\emph{Step 2: mollification.} Extend the truncated function $w$ by even reflection
to $\chCR^n$. Its distributional gradient is the corresponding reflected
gradient and belongs to $L^2(\chCR^n)$. Mollify this even extension with a
radially symmetric kernel and restrict back to $\rnp$.
The resulting functions belong to $C^\infty(\overline{\rnp})$ and converge
to $w$ in $D^{1,2}(\rnp)$ by standard properties of mollifiers. Truncating
them as in Step~1 gives functions in $C_c^\infty(\overline{\rnp})$
converging to $w$. Combining the two steps completes the proof.
\end{proof}

\begin{lemma}\label{ch03:lem:reflection}
For $u\in D^{1,2}(\rnp)$ define its even extension by
$\tilde u(x',x_n):=u(x',|x_n|)$.  Then $\tilde u\in D^{1,2}(\chCR^n)$,
\begin{equation}\label{ch03:eq:doubling}
\int_{\chCR^n}|\nabla\tilde u|^2\chCdd=2\int_{\rnp}|\nabla u|^2\chCdd,
\qquad
\int_{\chCR^n}|\tilde u|^{2^*}\chCdd=2\int_{\rnp}|u|^{2^*}\chCdd,
\end{equation}
and in the sense of distributions
\begin{equation}\label{ch03:eq:distgrad}
\partial_{x_i}\tilde u(x',x_n)=
\begin{cases}
(\partial_{x_i}u)(x',|x_n|), & i=1,\dots,n-1,\\[2mm]
\mathrm{sgn}(x_n)\,(\partial_{x_n}u)(x',|x_n|), & i=n,
\end{cases}
\end{equation}
i.e.\ the tangential derivatives extend evenly and the normal
derivative extends \emph{oddly}; in particular no surface term
supported on $\{x_n=0\}$ appears in $\nabla\tilde u$.
\end{lemma}

\begin{proof}
The $L^{2^*}$ identity in \eqref{ch03:eq:doubling} is immediate by the
change of variables $x_n\mapsto -x_n$.  For the gradient we compute
against a test function $\varphi\in C_c^\infty(\chCR^n)$.  For
$i\le n-1$,
\begin{align*}
\int_{\chCR^n}\tilde u\,\partial_{x_i}\varphi\chCdd
&=\int_{\rnp}u(x',x_n)\bigl[\partial_{x_i}\varphi(x',x_n)
+\partial_{x_i}\varphi(x',-x_n)\bigr]\chCdd\\
&=\int_{\rnp}u\,\partial_{x_i}\bigl[\varphi(x',x_n)
+\varphi(x',-x_n)\bigr]\chCdd\\
&=-\int_{\rnp}\partial_{x_i}u\,
\bigl[\varphi(x',x_n)+\varphi(x',-x_n)\bigr]\chCdd,
\end{align*}
where the integration by parts is justified (first for
$u\in C_c^\infty(\overline{\rnp})$ and then in general by
Lemma~\ref{ch03:lem:dense}, the trace of the bracketed test function
being smooth) and the boundary term involves the value
$[\varphi(x',0)+\varphi(x',0)]$ times the trace of $u$ in
$L^1_{\mathrm{loc}}$ paired with a compactly supported function---the
boundary term is the integral over $\partial\rnp$ of
$u\,\nu_i[\,\cdot\,]=0$ because $\nu_i=0$ for $i\le n-1$, the normal
being the $e_n$ direction.  For $i=n$, set
$\psi(x',x_n):=\varphi(x',x_n)-\varphi(x',-x_n)$; then
\begin{align*}
\int_{\chCR^n}\tilde u\,\partial_{x_n}\varphi\chCdd
&=\int_{\rnp}u(x)\,\partial_{x_n}\psi(x)\chCdd
=-\int_{\rnp}\partial_{x_n}u\,\psi\chCdd
+\int_{\partial\rnp}u\,\psi\,\nu_n\,dx' ,
\end{align*}
and the boundary integral vanishes identically because
$\psi(x',0)=0$.  Hence
\begin{align*}
\int_{\chCR^n}\tilde u\,\partial_{x_n}\varphi\chCdd
&=-\int_{\rnp}\partial_{x_n}u(x)\,[\varphi(x',x_n)-\varphi(x',-x_n)]\chCdd\\
&=-\int_{\chCR^n}\bigl(\mathrm{sgn}\,x_n\bigr)\,
(\partial_{x_n}u)(x',|x_n|)\,\varphi\chCdd ,
\end{align*}
which is \eqref{ch03:eq:distgrad}.  The energy identity in
\eqref{ch03:eq:doubling} follows from \eqref{ch03:eq:distgrad} since
$|\nabla\tilde u(x',x_n)|^2=|\nabla u(x',|x_n|)|^2$ almost everywhere.
\end{proof}

\begin{remark}
The vanishing of the boundary term in the normal direction is the
analytic content of the statement ``the even extension has no jump'':
the test function $\psi$ used against the normal derivative is odd,
hence vanishes on the interface.  This is exactly where the argument
fails for an \emph{odd} extension or for the extension by zero---and
exactly why the whole construction is available in the free-trace
space $D^{1,2}(\rnp)$ but not in $H_0^1$.
\end{remark}

\subsection{The trace on the boundary hyperplane}

Since $D^{1,2}(\rnp)$ imposes no boundary condition, we record in
which sense its elements have a trace.

\begin{lemma}\label{ch03:lem:trace}
There is a bounded linear trace operator
$T:D^{1,2}(\rnp)\to L^2_{\mathrm{loc}}(\partial\rnp)$,
$Tu=u|_{\{x_n=0\}}$, satisfying for every $\varphi\in
C_c^\infty(\overline{\rnp})$ and every $R>0$,
\begin{equation}\label{ch03:eq:trace}
\int_{\{|x'|<R\}}|T\varphi|^2\,dx'
\le 2\,\|\varphi\|_{L^2(\rnp\cap B_R^+)}\,
\|\partial_{x_n}\varphi\|_{L^2(\rnp\cap B_R^+)} ,
\end{equation}
and more precisely, for every $u\in D^{1,2}(\rnp)$ and every cut-off
$\zeta\in C_c^\infty(\chCR^n)$ with $\zeta\equiv1$ on $B_R$,
\begin{equation}\label{ch03:eq:trace2}
\|Tu\|_{L^2(B_R\cap\partial\rnp)}
\le C(\zeta)\,\bigl(\|\nabla u\|_{L^2(\rnp)}
+\|u\|_{L^{2^*}(\rnp)}\bigr).
\end{equation}
The trace is \emph{free}: $T$ has dense image in
$L^2_{\mathrm{loc}}(\partial\rnp)$ (it contains
$C_c^\infty(\chCR^{n-1})$), and no linear boundary condition is
inherited from the space.  The sharp scale-invariant version of the
trace control is Escobar's inequality \eqref{ch03:eq:escobar}
\cite{ch02:Escobar1988}, which we do not need here.
\end{lemma}

\begin{proof}
For $\varphi\in C_c^\infty(\overline{\rnp})$ and each $x'\in\chCR^{n-1}$,
\begin{equation*}
|\varphi(x',0)|^2=-\int_0^\infty\partial_{x_n}|\varphi(x',t)|^2\,dt
=-2\int_0^\infty\varphi\,\partial_{x_n}\varphi\,dt ,
\end{equation*}
and \eqref{ch03:eq:trace} follows by Cauchy--Schwarz after integration in
$x'$.  For \eqref{ch03:eq:trace2}, apply \eqref{ch03:eq:trace} to $\zeta u$
(with $\zeta$ a cut-off that is $1$ on $B_R$ and supported in
$B_{2R}$, admissible by Lemma~\ref{ch03:lem:dense}):
$\|\zeta u\|_2\le|\mathrm{supp}\,\zeta|^{1/n}\|u\|_{2^*}$ by
H\"older, and $\|\partial_{x_n}(\zeta u)\|_2\le\|\nabla u\|_2+
\|\partial_{x_n}\zeta\|_\infty|\mathrm{supp}\,\zeta|^{1/n}
\|u\|_{2^*}$.  The density of Lemma~\ref{ch03:lem:dense} then defines $T$
on all of $D^{1,2}(\rnp)$, and $T$ is surjective onto a dense set
because $T(C_c^\infty(\overline{\rnp}))\supset C_c^\infty(\chCR^{n-1})$.
\end{proof}

\begin{remark}\label{ch03:rem:tracefree}
The content of Theorem~C1 may thus be summarized as follows: the
sharp Sobolev inequality on $\rnp$ with \emph{free} trace has best
constant $2^{-2/n}S$, exactly half of whose ``mass quantum'' is
visible from either side of the boundary.  With zero trace
($H_0^1$) the best constant is $S$ and is not attained on bounded
$C^{2}$ domains (Remark~\ref{ch03:rem:dirichlet2}); the free trace brings the
level down from $S$ to $2^{-2/n}S$.
\end{remark}

\begin{corollary}\label{ch03:cor:quotient}
For every $u\in D^{1,2}(\rnp)\setminus\{0\}$,
\begin{equation}\label{ch03:eq:quotientrel}
S_{\chCR^n}(\tilde u)
:=\frac{\|\nabla\tilde u\|_{L^2(\chCR^n)}^2}
{\|\tilde u\|_{L^{2^*}(\chCR^n)}^2}
=2^{1-\frac{2}{2^*}}S_+(u)=2^{2/n}S_+(u).
\end{equation}
\end{corollary}

\begin{proof}
By \eqref{ch03:eq:doubling},
\begin{equation*}
S_{\chCR^n}(\tilde u)
=\frac{2\|\nabla u\|_2^2}{\bigl(2\|u\|_{2^*}^{2^*}\bigr)^{2/2^*}}
=2^{1-2/2^*}S_+(u),
\qquad 1-\frac{2}{2^*}=1-\frac{n-2}{n}=\frac{2}{n}.\qedhere
\end{equation*}
\end{proof}

\subsection{Proof of Theorem~C1}

We recall the Aubin--Talenti classification \cite{ch03:Aubin76,ch04:Talenti1976}
(see also \cite[Chapter~1]{ch02:AubinBook1998}): the extremals of
\eqref{ch03:eq:sob} are exactly the functions $\pm c\,U_{z,t}$ of
\eqref{ch03:eq:bubblesrn}.

\begin{proof}[Proof of Theorem~C1]
\emph{Step 1: the inequality.}  Let $u\in D^{1,2}(\rnp)\setminus\{0\}$
and let $\tilde u$ be its even extension.  By \eqref{ch03:eq:sob} and
Corollary~\ref{ch03:cor:quotient},
\begin{equation*}
2^{2/n}S_+(u)=S_{\chCR^n}(\tilde u)\ge S,
\end{equation*}
which is \eqref{ch03:eq:c1}.

\emph{Step 2: sharpness.}  The standard bubble $U$ of
\eqref{ch03:eq:bubble} is radially symmetric, hence even in $x_n$; by
\eqref{ch03:eq:doubling} and $\int_{\chCR^n}|\nabla U|^2\chCdd=\int_{\chCR^n}
U^{2^*}\chCdd=S^{n/2}$ (Lemma~\ref{ch03:lem:bubbleintegrals} below),
\begin{equation}\label{ch03:eq:halfbubblevalue}
S_+(U\!\upharpoonright_{\rnp})
=\frac{\frac12 S^{n/2}}{\bigl(\frac12 S^{n/2}\bigr)^{2/2^*}}
=2^{2/2^*-1}S^{(n/2)(1-2/2^*)}
=2^{-2/n}S,
\end{equation}
using $(n/2)(1-2/2^*)=(n/2)(2/n)=1$.  Hence the constant is attained,
hence sharp.

\emph{Step 3: classification.}  Suppose $u\in D^{1,2}(\rnp)$ achieves
equality in \eqref{ch03:eq:c1}.  By \eqref{ch03:eq:quotientrel},
$S_{\chCR^n}(\tilde u)=S$, so $\tilde u$ is an extremal of
\eqref{ch03:eq:sob}; by the Aubin--Talenti classification,
$\tilde u=c\,U_{w,t}$ for some $c\neq0$, $w\in\chCR^n$, $t>0$.  But
$\tilde u$ is even in $x_n$, while $U_{w,t}$ is, up to scaling, a
strictly decreasing function of $|x-w|$ alone: in particular it has a
\emph{unique} maximum point, namely $x=w$.  Evenness forces
$U_{w,t}(x',x_n)=U_{w,t}(x',-x_n)$ for all $x$, i.e.\
$U_{w,t}=U_{Rw,t}$ where $R$ is the reflection across $\{x_n=0\}$;
two such bubbles coincide if and only if their centres and scales
coincide (the centre is the unique maximum point, the scale is
determined by the value at the centre), hence $w=Rw$, i.e.\
$w_n=0$.  Therefore $u=\tilde u|_{\rnp}=c\,U_{w,t}$ with
$w\in\partial\rnp$.  Conversely, every bubble centred on
$\{x_n=0\}$ is even in $x_n$, so the computation of Step~2 applies to
it (the equality case is preserved by the invariances of
Section~\ref{ch03:sec:deficit}), and every such restriction is an
extremal.
\end{proof}

\subsection{Bubble integrals}

For the reader's convenience, and because the constants matter in the
bookkeeping of Section~\ref{ch03:sec:global}, we record the standard
computations.

\begin{lemma}\label{ch03:lem:bubbleintegrals}
With $U$ as in \eqref{ch03:eq:bubble},
\begin{equation}\label{ch03:eq:bubbleintegrals}
\int_{\chCR^n}|\nabla U|^2\chCdd=\int_{\chCR^n}U^{2^*}\chCdd=S^{n/2},
\qquad
S=\pi n(n-2)\Bigl(\frac{\Gamma(n/2)}{\Gamma(n)}\Bigr)^{2/n}.
\end{equation}
\end{lemma}

\begin{proof}
A direct computation (expanding $\Delta(1+|x|^2)^{-(n-2)/2}$) gives
\begin{equation}\label{ch03:eq:yamabe}
-\Delta U=[n(n-2)]^{\frac{n-2}{4}}n(n-2)\bigl(1+|x|^2\bigr)^{-\frac{n+2}{2}}
=U^{2^*-1},
\end{equation}
since $\frac{n+2}{2}=\frac{n-2}{2}\cdot(2^*-1)$ and
$[n(n-2)]^{\frac{n-2}{4}(2^*-1)}=[n(n-2)]^{\frac{n+2}{4}}$.
Multiplying \eqref{ch03:eq:yamabe} by $U$ and integrating by parts (valid
since $U$ and $|\nabla U|$ decay like $|x|^{-(n-2)}$ and
$|x|^{-(n-1)}$) gives $\int|\nabla U|^2\chCdd=\int U^{2^*}\chCdd=:I$.
Since $U$ is an extremal for \eqref{ch03:eq:sob}, $I=S\,I^{2/2^*}$, i.e.\
$I^{1-2/2^*}=S$, $I=S^{n/2}$.  Finally,
\begin{align*}
I&=[n(n-2)]^{n/2}\int_{\chCR^n}\bigl(1+|x|^2\bigr)^{-n}\chCdd
=[n(n-2)]^{n/2}\omega_{n-1}\int_0^\infty\frac{r^{n-1}}{(1+r^2)^n}\,dr\\
&=[n(n-2)]^{n/2}\cdot\frac{2\pi^{n/2}}{\Gamma(n/2)}
\cdot\frac12 B\Bigl(\frac n2,\frac n2\Bigr)
=[n(n-2)]^{n/2}\pi^{n/2}\frac{\Gamma(n/2)}{\Gamma(n)},
\end{align*}
using $r^2=s$, $\int_0^\infty s^{n/2-1}(1+s)^{-n}\,ds
=B(n/2,n/2)=\Gamma(n/2)^2/\Gamma(n)$, and
$\omega_{n-1}=2\pi^{n/2}/\Gamma(n/2)$.  Taking the power $2/n$ yields
the stated value of $S$.
\end{proof}

\begin{corollary}\label{ch03:cor:halfbubbleintegrals}
$\displaystyle\int_{\rnp}|\nabla U|^2\chCdd=\int_{\rnp}U^{2^*}\chCdd
=\frac12 S^{n/2}=:A$, and $S_+(U\!\upharpoonright_{\rnp})=2^{-2/n}S$.
\end{corollary}

\begin{proof}
$U$ is even in $x_n$, so both integrals split in half; the quotient
was computed in \eqref{ch03:eq:halfbubblevalue}.
\end{proof}

\subsection{Quadrant-type domains}

For $1\le k\le n-1$ recall
$\rnk=\{x\in\chCR^n:x_{n-k+1}>0,\dots,x_n>0\}$ and
$D^{1,2}(\rnk)=\{u\in L^{2^*}(\rnk):\nabla u\in L^2(\rnk)\}$ (again
with no boundary condition).  Denote by $R_j$ the reflection across
$\{x_j=0\}$ and by $G_k\cong(\mathbb Z/2\mathbb Z)^k$ the group
generated by $R_{n-k+1},\dots,R_n$.

\begin{corollary}
\label{ch03:cor:quadrant}
For every $u\in D^{1,2}(\rnk)$,
\begin{equation}\label{ch03:eq:quadrantineq}
\int_{\rnk}|\nabla u|^2\chCdd
\ge 2^{-2k/n}S\Bigl(\int_{\rnk}|u|^{2^*}\chCdd\Bigr)^{2/2^*} .
\end{equation}
The constant is sharp, with equality exactly for the restrictions of
bubbles centred on the corner subspace
$\{x_{n-k+1}=\dots=x_n=0\}$.
\end{corollary}

\begin{proof}
Extend $u$ to $\tilde u$ on $\chCR^n$ by $k$ successive even reflections:
first evenly in $x_n$, then in $x_{n-1}$, and so on.  Each reflection
doubles the energy and the $L^{2^*}$-mass by
Lemma~\ref{ch03:lem:reflection} (applied to the current partially extended
function, which is smooth up to each new interface after the density
argument), so after $k$ reflections
\begin{equation*}
\|\nabla\tilde u\|_{L^2(\chCR^n)}^2=2^k\|\nabla u\|_{L^2(\rnk)}^2,
\qquad
\|\tilde u\|_{L^{2^*}(\chCR^n)}^{2^*}=2^k\|u\|_{L^{2^*}(\rnk)}^{2^*},
\end{equation*}
and the full-space Sobolev inequality gives
\begin{equation*}
2^k\|\nabla u\|_2^2\ge S\,\bigl(2^k\bigr)^{2/2^*}\|u\|_{2^*}^2
\quad\Longleftrightarrow\quad
\|\nabla u\|_2^2\ge 2^{k(2/2^*-1)}S\,\|u\|_{2^*}^2
=2^{-2k/n}S\|u\|_{2^*}^2 .
\end{equation*}
Sharpness: a bubble centred on the corner subspace is invariant under
$G_k$, hence splits its energy and mass equally among the $2^k$
quadrants, and the computation \eqref{ch03:eq:halfbubblevalue} with $2$
replaced by $2^k$ applies.  Classification: if equality holds, the
extension $\tilde u$ is a full-space extremal, hence a bubble
$c\,U_{w,t}$; being invariant under each $R_j$, $j=n-k+1,\dots,n$,
its unique maximum point $w$ must be fixed by each $R_j$, i.e.\
$w$ lies on the corner subspace.
\end{proof}

\begin{remark}\label{ch03:rem:geometry}
The cases $k=1$ (half-space), $k=2$ (quarter-space) are the most
relevant for boundary blow-up analysis; for $k=n-1$ the domain is the
positive orthant.  The corner subspace has dimension $n-k$, and the
bubble manifold has $(n-k)+1+1$ parameters including the amplitude.
\end{remark}

\begin{remark}\label{ch03:rem:escobar}
Escobar \cite{ch02:Escobar1988} proved the sharp trace inequality
\eqref{ch03:eq:escobar} with best constant
$S_{Esc}=(n-2)\bigl(\int_{\chCR^{n-1}}(1+|x'|^2)^{-(n-1)}dx'\bigr)^{1/(n-1)}$,
the extremals being positive multiples of $(\varepsilon/((\varepsilon+x_{n})^{2}+|x'-z|^{2}))^{(n-2)/2}$ for $\varepsilon>0$ and $z\in\partial\rnp$, whose boundary traces are positive multiples of the boundary restrictions of $U_{z,t}$.  The two inequalities are related but
independent: \eqref{ch03:eq:c1} controls the bulk $L^{2^*}$-norm by the
Dirichlet energy, while \eqref{ch03:eq:escobar} controls the boundary
$L^{2(n-1)/(n-2)}$-norm.  Escobar's proof also proceeds by
conformal compactification to the hemisphere, which is the same
geometric device we use for the spectral analysis of
Section~\ref{ch03:sec:spectral}; the boundary Yamabe problem is treated in
\cite{ch03:Escobar92}.  The quantitative stability of \eqref{ch03:eq:escobar}
is a genuinely different question from ours (different quotient,
different deficit); see Remark~\ref{ch03:op:escobar}.
\end{remark}

\begin{remark}\label{ch03:rem:dirichlet2}
For any open $\Omega\subsetneq\chCR^n$, the Dirichlet quotient
$m(\Omega):=\inf_{H_0^1(\Omega)\setminus\{0\}}
\|\nabla u\|_2^2/\|u\|_{2^*}^2$ satisfies $m(\Omega)=S$: the lower
bound follows from the trivial extension $H_0^1(\Omega)\hookrightarrow
D^{1,2}(\chCR^n)$, and the upper bound from testing against a bubble
concentrating at an interior point of $\Omega$ (see e.g.\
\cite{ch04:BrezisNirenberg1983} or \cite[Chapter~4]{ch02:StruweBook2008}).  The
infimum is not attained on bounded $C^{2}$ domains: a minimizer extended
by zero would be a full-space extremal vanishing on the nonempty open
exterior, contradicting the strong maximum principle applied to
$-\Delta U=U^{2^*-1}$.  In
particular the half-bubble level $2^{-2/n}S$ plays no role for
$H_0^1(\Omega)$: a boundary-centred bubble does not belong to
$H_0^1(\Omega)$ since its trace on $\partial\Omega$ is strictly
positive.  The present paper is concerned exclusively with the
free-trace space \eqref{ch03:eq:d12def}, where $2^{-2/n}S$ \emph{is} the
correct sharp constant; on bounded domains this corresponds to
Neumann/Robin boundary conditions, in the spirit of
\cite{ch03:NiTakagi91}.
\end{remark}

\section{The conformal group, the deficit, and the bubble manifold}
\label{ch03:sec:deficit}

\subsection{Conformal invariance}

The half-space $\rnp$ is preserved by three families of
transformations: tangential translations $x\mapsto x-(z',0)$,
$z'\in\chCR^{n-1}$; dilations $x\mapsto x/t$, $t>0$; and it is of course
preserved by multiplication of functions by constants.  Define
accordingly, for $u\in D^{1,2}(\rnp)$,
\begin{equation}\label{ch03:eq:group}
(\cT_{z',t}u)(x):=t^{-\frac{n-2}{2}}u\Bigl(\frac{x-(z',0)}{t}\Bigr),
\qquad z'\in\chCR^{n-1},\ t>0.
\end{equation}

\begin{lemma}\label{ch03:lem:invariance}
For every $u\in D^{1,2}(\rnp)$, $c\neq0$, $z'\in\chCR^{n-1}$, $t>0$:
\begin{equation*}
S_+(c\,\cT_{z',t}u)=S_+(u).
\end{equation*}
\end{lemma}

\begin{proof}
Multiplication by $c$ leaves the quotient invariant because numerator
and denominator are both quadratic.  For $\cT_{z',t}$, the change of
variables $y=(x-(z',0))/t$ maps $\rnp$ onto itself (the condition
$x_n>0$ is preserved since $z_n=0$), $dy=t^{-n}dx$, and
$\nabla_x(\cT_{z',t}u)=t^{-n/2}(\nabla u)(y)$, so
\begin{equation*}
\int_{\rnp}|\nabla\cT_{z',t}u|^2\chCdd=\int_{\rnp}|\nabla u|^2\,dy,
\qquad
\int_{\rnp}|\cT_{z',t}u|^{2^*}\chCdd=\int_{\rnp}|u|^{2^*}\,dy,
\end{equation*}
because $t^{-n/2\cdot2}t^n=1$ and $t^{-(n-2)2^*/2}t^n=t^{-n}t^n=1$.
\end{proof}

\begin{remark}
The normal translations $x\mapsto x-se_n$ do \emph{not} preserve the
domain, and consequently the full-space conformal group is cut down to
an $n$-parameter group ($n-1$ tangential translations plus one
dilation) on normalized functions.  This is the analytic reason why
the bubble manifold $\cM_0$ of \eqref{ch03:eq:manifold} is $n$-dimensional
while the full-space normalized bubble manifold is $(n+1)$-dimensional:
the normal translation direction is absent.  We will see the same
phenomenon at the spectral level in Section~\ref{ch03:sec:spectral}: the
spherical harmonic $X_n$, which generates normal translations on
$\chCR^n$, is odd in $X_n$ and is excluded by the Neumann condition on
the hemisphere.
\end{remark}

\subsection{The geometry of the bubble manifold}

The normalized bubble manifold $\cM_0=\{U_{z,t}:z\in\partial\rnp,
t>0\}$ is the orbit of $U$ under the $n$-parameter group
\eqref{ch03:eq:group}.  Its tangent space at $U$ is
\begin{equation}\label{ch03:eq:tangentspace}
T_U\cM_0=\mathrm{span}\Bigl\{\partial_{z_i}U_{z,t}\big|_{(0,1)}
\ (i=1,\dots,n-1),\ \partial_tU_{z,t}\big|_{(0,1)}\Bigr\},
\end{equation}
and the tangent vectors can be computed explicitly
(\eqref{ch03:eq:tangent1}--\eqref{ch03:eq:tangent2} below).  We record their
metric properties, which will be used in the local analysis of
Section~\ref{ch03:sec:spectral}.

\begin{lemma}\label{ch03:lem:metric}
The tangent vectors \eqref{ch03:eq:tangentspace} are pairwise orthogonal
in $\dot H^1(\rnp)$, and they all have the same norm:
\begin{equation}\label{ch03:eq:metric}
\bigl\|\nabla\partial_{z_i}U_{z,t}\big|_{(0,1)}\bigr\|_2^2
=\bigl\|\nabla\partial_tU_{z,t}\big|_{(0,1)}\bigr\|_2^2
=\frac{n^2-4}{8(n+1)}\,S^{n/2},
\qquad i=1,\dots,n-1 .
\end{equation}
In particular the metric induced by the $\dot H^1$ scalar product on
$\cM_0\ni U_{z,t}$ at $(0,1)$ is $\frac{n^2-4}{8(n+1)}S^{n/2}$ times
the Euclidean metric of the parameters $(z,t)\in\chCR^{n-1}\times(0,
\infty)$.
\end{lemma}

\begin{proof}
Since each tangent vector $\phi$ solves
$-\Delta\phi=(2^*-1)U^{2^*-2}\phi$ on $\rnp$ with Neumann boundary
condition (differentiate \eqref{ch03:eq:el}), we have
$\|\nabla\phi\|_2^2=(2^*-1)\int_{\rnp}U^{2^*-2}\phi^2\chCdd$, and it
suffices to compute the weighted $L^2$ norms.  Write
$a=[n(n-2)]^{(n-2)/4}$ and note $a^2n(n-2)=[n(n-2)]^{n/2}$,
$U^{2^*-2}=n(n-2)(1+|x|^2)^{-2}$.  Radial integrals over the
half-space use
$\int_{\rnp}f(|x|)\chCdd=\frac{\omega_{n-1}}2\int_0^\infty r^{n-1}f(r)\,dr$
and the identities (with $\alpha=n/2$)
\begin{equation}\label{ch03:eq:betaids}
\int_0^\infty\frac{r^{n+1}}{(1+r^2)^{n+2}}dr
=\frac12B(\alpha+1,\alpha+1)
=\frac{n\,B(\alpha,\alpha)}{8(n+1)},
\quad
\int_0^\infty\frac{(r^2-1)^2r^{n-1}}{(1+r^2)^{n+2}}dr
=\frac{B(\alpha,\alpha)}{2(n+1)},
\end{equation}
which follow from $\frac12\int_0^\infty s^{\alpha}(1+s)^{-n-2}ds
=\frac12B(\alpha+1,\alpha+1)$ etc., together with
$B(\alpha+1,\alpha+1)=\frac{\alpha}{2(2\alpha+1)}B(\alpha,\alpha)$
and $B(\alpha+2,\alpha)=\frac{\alpha+1}{2(2\alpha+1)}B(\alpha,\alpha)$,
combined as
$\frac12B(\alpha+2,\alpha)-B(\alpha+1,\alpha+1)
+\frac12B(\alpha,\alpha+2)=\frac{B(\alpha,\alpha)}{2(n+1)}$.
Recall from Lemma~\ref{ch03:lem:bubbleintegrals} that
$\frac{\omega_{n-1}}2B(\frac n2,\frac n2)
=S^{n/2}[n(n-2)]^{-n/2}$.

For the translation modes \eqref{ch03:eq:tangent1}, using that the angular
average of $x_i^2/|x|^2$ over the hemisphere is $1/n$,
\begin{align*}
\int_{\rnp}U^{2^*-2}(\partial_{z_i}U)^2\chCdd
&=(n-2)^2[n(n-2)]^{n/2}\cdot\frac1n\cdot\frac{\omega_{n-1}}2
\int_0^\infty\frac{r^{n+1}}{(1+r^2)^{n+2}}dr\\
&=(n-2)^2[n(n-2)]^{n/2}\cdot\frac1n\cdot
\frac{S^{n/2}[n(n-2)]^{-n/2}}{B(\frac n2,\frac n2)}
\cdot\frac{B(\frac n2,\frac n2)\,n}{8(n+1)}\\
&=\frac{(n-2)^2}{8(n+1)}S^{n/2}.
\end{align*}
For the dilation mode \eqref{ch03:eq:tangent2},
\begin{align*}
\int_{\rnp}U^{2^*-2}(\partial_tU)^2\chCdd
&=\Bigl(\frac{n-2}2\Bigr)^2[n(n-2)]^{n/2}\cdot\frac{\omega_{n-1}}2
\int_0^\infty\frac{(r^2-1)^2r^{n-1}}{(1+r^2)^{n+2}}dr\\
&=\Bigl(\frac{n-2}2\Bigr)^2[n(n-2)]^{n/2}\cdot
\frac{S^{n/2}[n(n-2)]^{-n/2}}{B(\frac n2,\frac n2)}
\cdot\frac{B(\frac n2,\frac n2)}{2(n+1)}\\
&=\frac{(n-2)^2}{8(n+1)}S^{n/2},
\end{align*}
the same value.  Multiplying by $2^*-1=\frac{n+2}{n-2}$ gives
\eqref{ch03:eq:metric}.  Orthogonality: for $i\neq j$,
$\langle\partial_{z_i}U,\partial_{z_j}U\rangle_{\dot H^1}
=(2^*-1)\int U^{2^*-2}\partial_{z_i}U\,\partial_{z_j}U\chCdd=0$ because
the integrand is odd in $x_i$ (and even in all other variables); the
same parity argument in $x_i$ gives
$\langle\partial_tU,\partial_{z_i}U\rangle_{\dot H^1}=0$.
\end{proof}

\begin{remark}\label{ch03:rem:equalnorms}
The equality of the $n$ norms in \eqref{ch03:eq:metric} is not a
coincidence: on the hemisphere (Section~\ref{ch03:sec:spectral}) the
tangent vectors correspond to the restrictions of the coordinate
functions $X_1,\dots,X_{n-1},X_{n+1}$, whose $H^1$-norms on $\snp$
are all equal by the symmetries of the hemisphere.  The common value
can equivalently be computed as
$\mathrm{const}^2\bigl(\lambda_1+\frac{n(n-2)}4\bigr)
\int_{\snp}X_{n+1}^2\,dV_{\Sn}$ with
$\int_{\snp}X_{n+1}^2dV=\frac{|\Sn|}{2(n+1)}$; the agreement of the
two computations is a check of the Legendre duplication formula
$\Gamma(\frac n2)\Gamma(\frac{n+1}2)=2^{1-n}\sqrt\pi\,\Gamma(n)$.
\end{remark}

\subsection{The deficit and the distance}

\begin{definition}\label{ch03:def:deficit}
For $u\in D^{1,2}(\rnp)\setminus\{0\}$ the (quotient) \emph{deficit}
is $\delta(u):=S_+(u)-2^{-2/n}S\ge0$; the \emph{energy deficit} is
$\mathfrak d(u):=\|\nabla u\|_2^2-2^{-2/n}S\|u\|_{2^*}^2\ge0$.  Both
vanish exactly on the extremal manifold $\cM=\{c\,U_{z,t}:
z\in\partial\rnp,t>0,c\neq0\}$, by Theorem~\ref{ch03:thm:C1}.  The
distance to the normalized bubble manifold is defined by
\eqref{ch03:eq:distdef}.
\end{definition}

The two deficits are related by
\begin{equation}\label{ch03:eq:deficits}
\mathfrak d(u)=\|u\|_{2^*}^2\,\delta(u),
\end{equation}
and $\delta$ is invariant under the full conformal group including the
amplitude, while $\mathfrak d$ is quadratic in the amplitude.  The
distance \eqref{ch03:eq:distdef} is invariant under \eqref{ch03:eq:group} but
\emph{not} under multiplication by constants (since $\cM_0$ consists
of normalized bubbles); this is why Theorems~C3 and~C4 are stated
under the normalization $\|u\|_{2^*}=\|U\|_{2^*}=A^{1/2^*}$.

\begin{lemma}\label{ch03:lem:distcont}
The function $u\mapsto\chCdist(u,\cM_0)$ is continuous on
$D^{1,2}(\rnp)\setminus\{0\}$, and
$\chCdist(u,\cM_0)^2\le2\bigl(\|\nabla u\|_2^2+\|\nabla U\|_2^2\bigr)$.
\end{lemma}

\begin{proof}
The infimum of a family of $1$-Lipschitz functions
$u\mapsto\|\nabla(u-U_{z,t})\|$ is $1$-Lipschitz, hence continuous.
The bound follows from the triangle inequality
$\|\nabla(u-U_{z,t})\|\le\|\nabla u\|+\|\nabla U\|$ and
$(a+b)^2\le2a^2+2b^2$ applied at any fixed $(z,t)$.
\end{proof}

\begin{lemma}\label{ch03:lem:attain}
Let $u\in D^{1,2}(\rnp)\setminus\{0\}$.  If
\begin{equation}\label{ch03:eq:attaincond}
\chCdist(u,\cM_0)^2<\|\nabla u\|_2^2+\|\nabla U\|_2^2,
\end{equation}
then the infimum in \eqref{ch03:eq:distdef} is attained at some
$(z,t)\in\partial\rnp\times(0,\infty)$.  Condition
\eqref{ch03:eq:attaincond} holds in particular whenever $\delta(u)$ is
sufficiently small (depending on $\|\nabla u\|_2$) or, more precisely,
whenever $\chCdist(u,\cM_0)$ is small.
\end{lemma}

\begin{proof}
Let $(z_k,t_k)$ be a minimizing sequence,
$d:=\chCdist(u,\cM_0)=\lim_k\|\nabla(u-U_{z_k,t_k})\|_2$.
The bubbles $U_{z_k,t_k}$ have constant norm $\|\nabla U\|_2$, hence a
subsequence converges weakly in $D^{1,2}(\rnp)$ to some
$V\in D^{1,2}(\rnp)$.

\emph{Claim: if $|z_k|+|\log t_k|\to\infty$, then $V=0$ and
$\|\nabla(u-U_{z_k,t_k})\|_2^2\to\|\nabla u\|_2^2+\|\nabla U\|_2^2$.}
Indeed, for any fixed $\varphi\in C_c^\infty(\overline{\rnp})$,
\begin{equation*}
\int_{\rnp}\nabla U_{z_k,t_k}\cdot\nabla\varphi\chCdd
=t^{-(n-2)/2}\int_{\rnp}
\nabla U\Bigl(\frac{x-z_k}{t_k}\Bigr)\cdot\nabla\varphi(x)\chCdd .
\end{equation*}
If $t_k\to0$, the mass of $\nabla U_{z_k,t_k}$ concentrates at
$(z_k,0)$ and the integral tends to $0$ by the change of variables
$y=(x-z_k)/t_k$ and dominated convergence; if $t_k\to\infty$, then
$U_{z_k,t_k}\to0$ uniformly on compact sets while
$\|\nabla U_{z_k,t_k}\|_2$ stays bounded, so the integral tends to
$0$; if $|z_k|\to\infty$ with $t_k$ bounded away from $0$ and
$\infty$, $U_{z_k,t_k}\to0$ uniformly on compact sets as well.  The
general case $|z_k|+|\log t_k|\to\infty$ follows by splitting into
subsequences.  Since $C_c^\infty(\overline{\rnp})$ is dense in the
dual of the Hilbert space $D^{1,2}(\rnp)$ (Lemma~\ref{ch03:lem:dense}),
this proves $U_{z_k,t_k}\rightharpoonup0$ weakly, and therefore
\begin{equation*}
\|\nabla(u-U_{z_k,t_k})\|_2^2
=\|\nabla u\|_2^2+\|\nabla U\|_2^2
-2\langle u,U_{z_k,t_k}\rangle_{\dot H^1}
\to\|\nabla u\|_2^2+\|\nabla U\|_2^2>d^2,
\end{equation*}
contradicting the minimizing property for large $k$.

Hence $(z_k,t_k)$ stays in a compact subset of
$\chCR^{n-1}\times(0,\infty)$ (recall $z_k=(z_k',0)$), and a subsequence
converges to some $(z,t)$ with $t>0$.  Then $U_{z_k,t_k}\to U_{z,t}$
strongly in $D^{1,2}(\rnp)$ (dominated convergence of the gradients),
and $\|\nabla(u-U_{z,t})\|_2=d$.

For the last statement: if $\chCdist(u,\cM_0)$ is small enough then
\eqref{ch03:eq:attaincond} holds because
$\|\nabla u\|_2^2+\|\nabla U\|_2^2>0$ is fixed while
$d^2<\weps^2$.
\end{proof}

\begin{lemma}\label{ch03:lem:el}
Every extremal $U_{z,t}\in\cM_0$ satisfies
\begin{equation}\label{ch03:eq:el}
-\Delta U_{z,t}=U_{z,t}^{2^*-1}\quad\text{in }\rnp,
\qquad
\partial_{x_n}U_{z,t}=0\quad\text{on }\partial\rnp,
\end{equation}
in the weak sense: for every $\varphi\in D^{1,2}(\rnp)$,
\begin{equation}\label{ch03:eq:elweak}
\int_{\rnp}\nabla U_{z,t}\cdot\nabla\varphi\chCdd
=\int_{\rnp}U_{z,t}^{2^*-1}\varphi\chCdd .
\end{equation}
In particular $U_{z,t}$ is a critical point of $S_+$ on
$D^{1,2}(\rnp)\setminus\{0\}$.
\end{lemma}

\begin{proof}
Equation \eqref{ch03:eq:yamabe} holds on $\chCR^n$, hence on $\rnp$.  Since
$U_{z,t}$ is even in $x_n$ about $z_n=0$, its normal derivative
$\partial_{x_n}U_{z,t}$ is odd in $x_n$; being smooth it vanishes at
$x_n=0$.  The weak formulation \eqref{ch03:eq:elweak} follows by
integration by parts, the boundary term vanishing because
$\partial_{x_n}U_{z,t}=0$ on the boundary.  Criticality of the
quotient: for $v\in D^{1,2}(\rnp)$,
\begin{align*}
\frac{d}{d\weps}\Big|_0 S_+(U+\weps v)
&=\|U\|_{2^*}^{-2}\Bigl(2\int\nabla U\cdot\nabla v
-S_+(U)\cdot\tfrac{2}{2^*}\|U\|_{2^*}^{2-2^*}\,2^*\!\int U^{2^*-1}v
\Bigr)\\
&=2\|U\|_{2^*}^{-2}\Bigl(\int\nabla U\cdot\nabla v
-2^{-2/n}S\,A^{(2-2^*)/2^*}\int U^{2^*-1}v\Bigr)=0,
\end{align*}
by \eqref{ch03:eq:elweak}, because
$2^{-2/n}S\,A^{(2-2^*)/2^*}=2^{-2/n}S\,A^{-2/n}=1$: indeed
$(2-2^*)/2^*=-2/n$ and
$2^{-2/n}S=A/A^{2/2^*}=A^{1-2/2^*}=A^{2/n}$.
\end{proof}

\section{Spectral analysis at the half-bubble}
\label{ch03:sec:spectral}

This section is the computational core of the paper.  We compute the
second variation of the quotient at a half-bubble
(Subsection~\ref{ch03:subsec:secondvar}), transform the resulting weighted
eigenvalue problem to the hemisphere by stereographic projection
(Subsections~\ref{ch03:subsec:conformal}--\ref{ch03:subsec:hemisphere}), solve
it completely (Subsection~\ref{ch03:subsec:resolution}), and draw the
coercivity consequences, proving Theorems~C2 and~C3
(Subsections~\ref{ch03:subsec:gap}--\ref{ch03:subsec:local}).

\subsection{The second variation of the quotient}
\label{ch03:subsec:secondvar}

By the invariances of Section~\ref{ch03:sec:deficit} it suffices to work at
the standard bubble $U=U_{0,1}$.  Let $v\in D^{1,2}(\rnp)$ and let
$u_\weps:=U+\weps v$, subject to the constraint
\begin{equation}\label{ch03:eq:constraint}
\int_{\rnp}|u_\weps|^{2^*}\chCdd=\int_{\rnp}U^{2^*}\chCdd=A .
\end{equation}
We compute the expansion of $S_+(u_\weps)$ up to second order in
$\weps$.  The building blocks are the expansions of the two integrals.

\begin{lemma}\label{ch03:lem:secondvar}
There are constants $\sigma\in(0,1]$ and $C>0$ (depending only on $n$)
such that, for every $v\in D^{1,2}(\rnp)$ and $|\weps|\le1$,
\begin{align}
\int_{\rnp}|U+\weps v|^{2^*}\chCdd
&=A+2^*\weps\int U^{2^*-1}v
+\frac{2^*(2^*-1)}{2}\weps^2\int U^{2^*-2}v^2+\cR_1,
\label{ch03:eq:massexp}\\
\cR_1&\le C\bigl(|\weps|^{2+\sigma}\|\nabla v\|_2^{2+\sigma}
+|\weps|^{2^*}\|\nabla v\|_2^{2^*}\bigr),
\label{ch03:eq:remainder}
\end{align}
where the integrals are over $\rnp$, and
\begin{equation}\label{ch03:eq:energyexp}
\int_{\rnp}|\nabla(U+\weps v)|^2\chCdd
=A+2\weps\int_{\rnp}U^{2^*-1}v\chCdd+\weps^2\int_{\rnp}|\nabla v|^2\chCdd .
\end{equation}
\end{lemma}

\begin{proof}
Equation \eqref{ch03:eq:energyexp} is exact: it is the binomial expansion
combined with the Euler--Lagrange identity \eqref{ch03:eq:elweak} for
$\varphi=v$.  For \eqref{ch03:eq:massexp} we use the pointwise inequality,
valid for $a>0$, $b\in\chCR$, $p=2^*\in(2,3]$ for $n\ge3$ (with
$p\in(2,3]$ exactly when $n\ge4$, and $p=6$ when $n=3$):
\begin{equation}\label{ch03:eq:pointwise}
\Bigl||a+b|^p-a^p-pa^{p-1}b-\tfrac{p(p-1)}{2}a^{p-2}b^2\Bigr|
\le C\bigl(a^{p-2-\sigma}|b|^{2+\sigma}+|b|^p\bigr),
\qquad \sigma:=\min\{1,p-2\}.
\end{equation}
(For $|b|\le a/2$ this is Taylor's theorem with
$\frac{p(p-1)(p-2)}{6}a^{p-3}b^3$ bounded by $C a^{p-2-\sigma}
|b|^{2+\sigma}$; for $|b|>a/2$ each term on the left is bounded by
$C|b|^p$.)  Applying \eqref{ch03:eq:pointwise} with $a=U$, $b=\weps v$,
integrating over $\rnp$, and using H\"older's inequality with the
pair $2^*/(2^*-2-\sigma)$, $2^*/(2+\sigma)$ (which are conjugate
since $(2^*-2-\sigma)+(2+\sigma)=2^*$) together with the Sobolev
embedding \eqref{ch03:eq:c1},
\begin{align*}
\int U^{2^*-2-\sigma}|\weps v|^{2+\sigma}
&\le \Bigl(\int U^{2^*}\Bigr)^{\frac{2^*-2-\sigma}{2^*}}
\Bigl(\int|\weps v|^{2^*}\Bigr)^{\frac{2+\sigma}{2^*}}\\
&\le A^{\frac{2^*-2-\sigma}{2^*}}
\bigl(2^{-2/n}S\bigr)^{-\frac{2+\sigma}{2}}
|\weps|^{2+\sigma}\|\nabla v\|_2^{2+\sigma},
\end{align*}
and $\int|\weps v|^{2^*}\le(2^{-2/n}S)^{-2^*/2}|\weps|^{2^*}
\|\nabla v\|_2^{2^*}$, which gives \eqref{ch03:eq:remainder}.
\end{proof}

\begin{proposition}\label{ch03:prop:secondvar}
Let $v\in D^{1,2}(\rnp)$ and let $\weps\mapsto u_\weps$ be any smooth
family with $u_0=U$, $u'_0=v$, satisfying the constraint
\eqref{ch03:eq:constraint}.  Then
\begin{equation}\label{ch03:eq:secondvar}
S_+(u_\weps)=2^{-2/n}S
+A^{-2/2^*}\weps^2\,q(v)+o(\weps^2)
\quad\text{as }\weps\to0,
\end{equation}
where $q$ is the quadratic form \eqref{ch03:eq:qdef}.  More precisely,
with $\sigma$ as in Lemma~\ref{ch03:lem:secondvar},
\begin{equation}\label{ch03:eq:secondvarquant}
\delta(U+\weps v)
=A^{-2/2^*}\weps^2q(v)+O\bigl(|\weps|^{2+\sigma}\|\nabla v\|_2^{2+\sigma}
+|\weps|^{2^*}\|\nabla v\|_2^{2^*}\bigr),
\end{equation}
the constraint \eqref{ch03:eq:constraint} being used to eliminate the
first-order terms.
\end{proposition}

\begin{proof}
Write
\begin{equation*}
L:=\intl_{\rnp}U^{2^*-1}v\chCdd,\qquad
G:=\intl_{\rnp}|\nabla v|^{2}\chCdd,\qquad
M:=\intl_{\rnp}U^{2^*-2}v^{2}\chCdd .
\end{equation*}
The full numerator and denominator are
\begin{equation*}
N(\weps)=A+2\weps L+\weps^{2}G,\qquad
D(\weps)=A+2^*\weps L+\frac{2^*(2^*-1)}{2}\weps^{2}M+\cR_1 .
\end{equation*}
Expanding $D(\weps)^{-2/2^*}$ and multiplying by $N(\weps)$, the terms
linear in $\weps$ cancel and
\begin{equation*}
\delta(u_\weps)=A^{-2/2^*}\weps^{2}
\Bigl[G-(2^*-1)M+(2^*-2)\frac{L^{2}}{A}\Bigr]
+o(\weps^{2}).
\end{equation*}
Moreover, the mass constraint gives
\begin{equation*}
2^*L=-\frac{2^*(2^*-1)}{2}\weps M-\frac{\cR_1}{\weps},
\end{equation*}
so $L=O(\weps)$ and the term involving $L^{2}$ is higher order. With
$q(v)=G-(2^*-1)M$, this proves \eqref{ch03:eq:secondvar}. The quantitative
form \eqref{ch03:eq:secondvarquant} follows by inserting the remainder
estimate of Lemma~\ref{ch03:lem:secondvar} in the same expansion.
\end{proof}

\begin{remark}\label{ch03:rem:qneg}
The quadratic form $q$ is \emph{not} positive on all of
$D^{1,2}(\rnp)$: for $v=U$,
\begin{equation*}
q(U)=A-(2^*-1)A=-(2^*-2)A=-\frac{4}{n-2}A<0 .
\end{equation*}
The direction $U$ is the amplitude direction, and it is removed by
the constraint \eqref{ch03:eq:constraint}, which forces $\int U^{2^*-1}v
=O(\weps\|\nabla v\|_2^2)$: the linear projection of $v$ onto $U$
(with respect to the weighted inner product) vanishes to first order.
We will exploit this in Subsection~\ref{ch03:subsec:local}.  The main
content of Theorem~C2 is that, after removing the amplitude direction
\emph{and} the $n$-dimensional kernel generated by the conformal
group, $q$ is positive definite with an explicit gap.
\end{remark}

\subsection{The weighted eigenvalue problem}

The quadratic form $q$ is associated with the operator
\begin{equation}\label{ch03:eq:linop}
\cL:=-\Delta-(2^*-1)U^{2^*-2}\qquad\text{on }\rnp,
\end{equation}
realized with the \emph{Neumann boundary condition}
$\partial_{x_n}v=0$ on $\partial\rnp$ (the natural boundary condition
of the variational problem: test functions in $D^{1,2}(\rnp)$ have
free trace, so the boundary term in the integration by parts is
$\int_{\partial\rnp}v\,\partial_{x_n}w$, which vanishes iff
$\partial_{x_n}w=0$).  Its spectral analysis amounts to the weighted
eigenvalue problem \eqref{ch03:eq:weighted}.  Note that $U^{2^*-2}(x)
=n(n-2)(1+|x|^2)^{-2}$ by \eqref{ch03:eq:bubble}.

\begin{remark}\label{ch03:rem:neumann}
The candidate eigenfunctions produced by the geometry,
$\partial_{z_i}U_{z,t}$ ($i\le n-1$) and $\partial_tU_{z,t}$, are all
even in $x_n$, hence satisfy the Neumann condition on $\{x_n=0\}$;
the normal translation $\partial_{z_n}U_{z,t}$ is odd in $x_n$ and
does \emph{not} satisfy it.  This is the spectral shadow of the fact
that the half-space conformal group has $n$ parameters instead of
$n+1$.
\end{remark}

\subsection{Conformal compactification to the hemisphere}
\label{ch03:subsec:conformal}

Let $\Sn\subset\chCR^{n+1}$ be the unit sphere with coordinates
$X=(X_1,\dots,X_n,X_{n+1})$ and round metric $g_{\Sn}$, and let
$\pi:\Sn\setminus\{P_S\}\to\chCR^n$, $P_S=(0,\dots,0,-1)$, be the
stereographic projection
\begin{equation}\label{ch03:eq:stereo}
\pi(X)=x,\qquad
x_i=\frac{X_i}{1+X_{n+1}}\ (i=1,\dots,n),
\end{equation}
with inverse
\begin{equation}\label{ch03:eq:stereoinv}
X_i=\frac{2x_i}{1+|x|^2}\ (i=1,\dots,n),\qquad
X_{n+1}=\frac{|x|^2-1}{|x|^2+1}.
\end{equation}
The metrics are related by
\begin{equation}\label{ch03:eq:conformalmetric}
g_{\Sn}=J^2\,g_{\chCR^n},\qquad
J(x):=\frac{2}{1+|x|^2},\qquad dV_{\Sn}=J^n\chCdd .
\end{equation}
Under \eqref{ch03:eq:stereoinv} the hyperplane $\{x_n=0\}$ maps to the
great sphere $\{X_n=0\}$, and $\rnp$ maps to the hemisphere
\begin{equation*}
\snp:=\{X\in\Sn:\ X_n>0\}.
\end{equation*}
To a function $v$ on $\chCR^n$ we associate the function $\bar v$ on
$\Sn$ by
\begin{equation}\label{ch03:eq:conformalchange}
v(x)=J(x)^{\frac{n-2}{2}}\bar v(X),\qquad X=\pi^{-1}(x).
\end{equation}

\begin{lemma}\label{ch03:lem:conformalrules}
For every $v,w\in D^{1,2}(\chCR^n)$ (resp.\ $\rnp$) and $\bar v,\bar w$
defined by \eqref{ch03:eq:conformalchange},
\begin{align}
\int_{\chCR^n}|\nabla v|^2\chCdd
&=\int_{\Sn}\Bigl(|\nabla_{\Sn}\bar v|^2+\frac{n(n-2)}{4}\bar v^2
\Bigr)\dV_{\Sn},\label{ch03:eq:energysphere}\\
\int_{\chCR^n}U^{2^*-2}v\,w\chCdd
&=\frac{n(n-2)}{4}\int_{\Sn}\bar v\,\bar w\dV_{\Sn},
\label{ch03:eq:masssphere}\\
\int_{\chCR^n}|v|^{2^*}\chCdd&=\int_{\Sn}|\bar v|^{2^*}\dV_{\Sn},
\label{ch03:eq:critsphere}
\end{align}
and the corresponding identities hold with $\chCR^n$, $\Sn$ replaced by
$\rnp$, $\snp$.  The constant function $\bar U\equiv
\bigl(\frac{n(n-2)}{4}\bigr)^{\frac{n-2}{4}}$ corresponds to the
bubble $U$.
\end{lemma}

\begin{proof}
Set $\alpha=(n-2)/2$ and $\nu:=n(n-2)/4$.  Since
$J^{\alpha}=2^{\alpha}[n(n-2)]^{-\alpha/2}U$ by \eqref{ch03:eq:bubble},
equation \eqref{ch03:eq:yamabe} gives
\begin{equation}\label{ch03:eq:Jeq}
-\Delta J^{\alpha}
=\nu\,J^{\alpha+2}.
\end{equation}
Now compute, with $v=J^\alpha\bar v$ (and $\bar v$ composed with
$\pi^{-1}$ understood),
\begin{align*}
|\nabla v|^2
&=J^{2\alpha}|\nabla\bar v|^2
+2J^\alpha\bar v\,\nabla J^\alpha\cdot\nabla\bar v
+\bar v^2|\nabla J^\alpha|^2 .
\end{align*}
Integrating the middle term by parts,
$2\int J^\alpha\bar v\nabla J^\alpha\cdot\nabla\bar v
=\frac12\int\nabla J^{2\alpha}\cdot\nabla\bar v^2
=-\frac12\int\bar v^2\Delta J^{2\alpha}$; since
$\Delta J^{2\alpha}=2J^\alpha\Delta J^\alpha+2|\nabla J^\alpha|^2$,
\begin{equation*}
|\nabla J^\alpha|^2-\frac12\Delta J^{2\alpha}
=-J^\alpha\Delta J^\alpha=\nu J^{2\alpha+2}
\end{equation*}
by \eqref{ch03:eq:Jeq}.  Hence, using $dx=J^{-n}dV_{\Sn}$ from
\eqref{ch03:eq:conformalmetric},
\begin{equation*}
\int_{\chCR^n}|\nabla v|^2\chCdd
=\int_{\Sn}\Bigl(J^{n-2}|\nabla\bar v|^2+\nu\,\bar v^2\Bigr)J^{-n}
dV_{\Sn}
=\int_{\Sn}\bigl(|\nabla_{\Sn}\bar v|^2+\nu\bar v^2\bigr)dV_{\Sn},
\end{equation*}
where $|\nabla_{\Sn}\bar v|^2=J^{-2}|\nabla\bar v|^2$ because
$g_{\Sn}=J^2g_{\chCR^n}$.  This is \eqref{ch03:eq:energysphere}; the boundary
term in the integration by parts vanishes since $v\in D^{1,2}$
(first for $v\in C_c^\infty$ and then by density).  For
\eqref{ch03:eq:masssphere}, note from \eqref{ch03:eq:bubble} that
\begin{equation}\label{ch03:eq:weightJ}
U^{2^*-2}(x)=n(n-2)\bigl(1+|x|^2\bigr)^{-2}=\nu\,J(x)^2,
\end{equation}
so
\begin{equation*}
\int_{\chCR^n}U^{2^*-2}vw\chCdd
=\nu\int_{\Sn}J^2\cdot J^{2\alpha}\bar v\bar w\,J^{-n}dV_{\Sn}
=\nu\int_{\Sn}\bar v\bar w\dV_{\Sn},
\end{equation*}
because $2+2\alpha-n=2+(n-2)-n=0$.  Identity \eqref{ch03:eq:critsphere} is
$v^{2^*}dx=J^{2^*\alpha-n}\bar v^{2^*}dV=\bar v^{2^*}dV$ since
$2^*\alpha=n$.  The statements for $\rnp$ follow by restriction, as
all integrands transform pointwise.  Finally,
$U=J^\alpha\cdot[n(n-2)/4]^{\alpha/2}$ since
$U=[n(n-2)]^{\alpha/2}(1+|x|^2)^{-\alpha}
=[n(n-2)]^{\alpha/2}2^{-\alpha}J^\alpha
=[n(n-2)/4]^{\alpha/2}J^\alpha$.
\end{proof}

\begin{corollary}\label{ch03:cor:qonsphere}
Under \eqref{ch03:eq:conformalchange}, the quadratic form \eqref{ch03:eq:qdef}
becomes
\begin{equation}\label{ch03:eq:qonsphere}
q(v)=\int_{\snp}\bigl(|\nabla_{\Sn}\bar v|^2-n\,\bar v^2\bigr)
\dV_{\Sn},
\end{equation}
and the weighted eigenvalue problem \eqref{ch03:eq:weighted} is equivalent
to
\begin{equation}\label{ch03:eq:sphereeigen}
-\Delta_{\Sn}\bar v=\lambda\,\bar v\quad\text{in }\snp,\qquad
\partial_{\nu}\bar v=0\quad\text{on }\partial\snp=\{X_n=0\},
\qquad
\mu=1+\frac{4\lambda}{n(n-2)}.
\end{equation}
\end{corollary}

\begin{proof}
By \eqref{ch03:eq:energysphere}--\eqref{ch03:eq:masssphere} with
$\nu=n(n-2)/4$ and $(2^*-1)\nu=\frac{n+2}{n-2}\cdot\frac{n(n-2)}{4}
=\frac{n(n+2)}{4}$,
\begin{equation*}
q(v)=\int_{\snp}\Bigl(|\nabla\bar v|^2+\nu\bar v^2
-\frac{n(n+2)}{4}\bar v^2\Bigr)dV
=\int_{\snp}\bigl(|\nabla\bar v|^2-n\bar v^2\bigr)dV ,
\end{equation*}
since $\frac{n(n+2)}{4}-\frac{n(n-2)}{4}=n$.  The eigenvalue problem
\eqref{ch03:eq:weighted}, written weakly as $\int\nabla v\nabla\varphi
=\mu\int U^{2^*-2}v\varphi$ for all $\varphi$, transforms by the same
rules into
$\int_{\snp}(\nabla\bar v\nabla\bar\varphi+\nu\bar v\bar\varphi)
=\mu\,\nu\int_{\snp}\bar v\bar\varphi$, i.e.\
$-\Delta_{\Sn}\bar v=(\mu-1)\nu\,\bar v$, which is
\eqref{ch03:eq:sphereeigen} with $\lambda=(\mu-1)n(n-2)/4$.  The Neumann
boundary condition is preserved: it is the natural condition of the
variational problem on both sides (equivalently, smooth even
functions in $x_n$ correspond to smooth functions on $\snp$ even
across the equator, whose normal derivative vanishes there).
\end{proof}

\subsection{The Neumann spectrum of the hemisphere}
\label{ch03:subsec:hemisphere}

Let $-\Delta_{\Sn}$ be the Laplace--Beltrami operator on the unit
sphere.  Its spectrum is
\begin{equation}\label{ch03:eq:spherespec}
\lambda_\ell=\ell(\ell+n-1),\qquad \ell=0,1,2,\dots,
\end{equation}
the eigenspace $\cE_\ell$ being the space of spherical harmonics of
degree $\ell$, i.e.\ restrictions to $\Sn$ of homogeneous harmonic
polynomials of degree $\ell$ in $\chCR^{n+1}$ (see e.g.\
\cite[Chapter~3]{ch02:AubinBook1998} and \cite{ch03:LiebLoss}).  The reflection
$R:X\mapsto(X_1,\dots,-X_n,X_{n+1})$ across the equator
$\{X_n=0\}$ commutes with $\Delta_{\Sn}$, so every eigenspace splits
into even and odd parts,
$\cE_\ell=\cE_\ell^{ev}\oplus\cE_\ell^{odd}$.

\begin{lemma}\label{ch03:lem:hemisphere}
The Neumann eigenfunctions of $-\Delta_{\Sn}$ on $\snp$ are exactly
the restrictions to $\snp$ of the even spherical harmonics
$\cE_\ell^{ev}$, $\ell=0,1,2,\dots$, with eigenvalues
$\lambda_\ell=\ell(\ell+n-1)$.
\end{lemma}

\begin{proof}
If $Y\in\cE_\ell^{ev}$, its normal derivative on the equator is odd
in $X_n$ (the normal direction at the equator is $\pm e_n$ and $Y$ is
even in $X_n$), hence vanishes; so $Y|_{\snp}$ is a Neumann
eigenfunction with eigenvalue $\lambda_\ell$.  Conversely, if
$-\Delta_{\snp}\bar v=\lambda\bar v$ with $\partial_\nu\bar v=0$ on
the equator, the even extension $\bar v^{ev}(X):=\bar v(RX)$-symmetric
continuation across the equator is a weak solution of
$-\Delta_{\Sn}\bar v^{ev}=\lambda\bar v^{ev}$ on all of $\Sn$ (the
Neumann condition is exactly the transmission condition across the
equator), hence smooth by elliptic regularity, hence an eigenfunction
of $-\Delta_{\Sn}$, i.e.\ a sum of spherical harmonics of eigenvalue
$\lambda$; being even, only the even parts survive.  Completeness:
$L^2(\snp)$ is spanned by restrictions of even harmonics because any
$f\in L^2(\snp)$ extends evenly to $f^{ev}\in L^2(\Sn)$, whose
spherical-harmonic expansion is even and converges in $L^2(\snp)$ as
well.
\end{proof}

\begin{remark}\label{ch03:rem:oddexcluded}
The odd harmonics correspond to the Dirichlet hemisphere.  The
lowest of them, $\ell=1$, $Y=X_n$, is the normal-translation mode
$\partial_{z_n}U_{z,t}$ of Remark~\ref{ch03:rem:neumann}: it satisfies
Dirichlet, not Neumann, boundary conditions on the equator.  This is
the spectral counterpart of the correction emphasized in
Remark~\ref{ch03:rem:dirichlet}: the Dirichlet and free-trace problems
have different spectra, and it is the \emph{even} (Neumann) sector
that matches the half-space quotient \eqref{ch03:eq:quotient}.
\end{remark}

\subsection{Zonal reduction and the Legendre-type ODE}
\label{ch03:subsec:zonal}

For the numerical verification of Section~\ref{ch03:sec:num}, and because
it makes the spectral structure completely explicit, we record the
reduction of \eqref{ch03:eq:sphereeigen} to zonal modes.  Write the polar
angle $\theta\in[0,\pi]$ from the pole $P_N=e_{n+1}$, so that
$X_{n+1}=\cos\theta$; functions of $\theta$ alone are automatically
even in $X_n$ (since $X_{n+1}$ is), hence are admissible Neumann
modes on $\snp$, and under \eqref{ch03:eq:stereoinv} they correspond to
\emph{radial} functions on $\rnp$, since
$X_{n+1}=(|x|^2-1)/(|x|^2+1)$.  A zonal
function $\bar v(X)=f(\theta)$ satisfies
\begin{equation}\label{ch03:eq:zonalgrad}
|\nabla_{\Sn}\bar v|^2=(\sin\theta)^{2(n-1)-2(n-1)}|f'|^2
=|f'(\theta)|^2,\qquad
\Delta_{\Sn}\bar v
=f''(\theta)+(n-1)\cot\theta\,f'(\theta),
\end{equation}
so the eigenvalue equation $-\Delta_{\Sn}\bar v=\lambda\bar v$ becomes
the Legendre-type ODE
\begin{equation}\label{ch03:eq:legendreode}
-\frac{1}{\sin^{n-1}\theta}\frac{d}{d\theta}
\Bigl(\sin^{n-1}\theta\,f'(\theta)\Bigr)=\lambda f(\theta),
\qquad \theta\in(0,\pi),
\end{equation}
with the regularity (no-flux) boundary conditions
\begin{equation}\label{ch03:eq:legendrebc}
\lim_{\theta\to0}\sin^{n-1}\theta\,f'(\theta)=0,
\qquad
\lim_{\theta\to\pi}\sin^{n-1}\theta\,f'(\theta)=0,
\end{equation}
which express the smoothness of $\bar v$ at the poles.  Substituting
$t=\cos\theta\in(-1,1)$ and $f(\theta)=g(t)$, \eqref{ch03:eq:legendreode}
takes the Gegenbauer form
\begin{equation}\label{ch03:eq:gegenbauer}
-\frac{d}{dt}\Bigl((1-t^2)^{n/2}g'(t)\Bigr)
=\lambda\,(1-t^2)^{(n-2)/2}g(t),
\end{equation}
or, after expanding,
\begin{equation}\label{ch03:eq:gegenbauer2}
(1-t^2)g''(t)-nt\,g'(t)+\lambda g(t)=0 .
\end{equation}
The regular solutions of \eqref{ch03:eq:gegenbauer2} are the Gegenbauer
polynomials: for $\lambda=\lambda_\ell=\ell(\ell+n-1)$, equation
\eqref{ch03:eq:gegenbauer2} admits the polynomial solution
\begin{equation}\label{ch03:eq:gegenbauerpoly}
g_\ell(t)=C_\ell^{\frac{n-1}{2}}(t),
\qquad
\frac{d}{dt}C_\ell^{\frac{n-1}{2}}(t)
=(n-1)\,C_{\ell-1}^{\frac{n+1}{2}}(t),
\end{equation}
$C_\ell^{(n-1)/2}$ being the Gegenbauer (ultraspherical) polynomial of
degree $\ell$ and parameter $(n-1)/2$.

Let us justify the completeness of the polynomial solutions.
Equation \eqref{ch03:eq:gegenbauer2} has regular singular points at
$t=\pm1$; writing the equation as
$g''+P(t)g'+Q(t)g=0$ with $P(t)=-nt/(1-t^2)$, the indicial equation
at $t=1$ is
\begin{equation}\label{ch03:eq:indicial}
\rho(\rho-1)+p_0\rho=0,
\qquad
p_0:=\lim_{t\to1}(t-1)P(t)=\frac n2,
\end{equation}
so $\rho\in\{0,-\frac{n-2}{2}\}$.  The $\rho=0$ solution is analytic
near $t=1$; the second solution behaves like
$(1-t)^{-(n-2)/2}$ (with an additional logarithm when the exponents
differ by an integer, $n\ge2$ even), and it is excluded by the energy
condition: near $X_{n+1}=1$ the spherical volume element is
comparable to $(1-t^2)^{(n-2)/2}dt\sim s^{(n-2)/2}ds$,
$s=1-t$, and for $\bar v\sim s^{-(n-2)/2}$,
\begin{equation*}
\int|\bar v|^2dV_{\Sn}\sim\int_0 s^{-(n-2)}s^{(n-2)/2}\,ds
=\int_0 s^{-(n-2)/2}\,ds=\infty
\qquad(n\ge3).
\end{equation*}
Hence only solutions regular at \emph{both} endpoints are admissible.
A polynomial ansatz $g(t)=\sum_{j\ge0}b_jt^j$ in
\eqref{ch03:eq:gegenbauer2} gives the two-term recurrence
\begin{equation}\label{ch03:eq:recurrence}
(j+2)(j+1)b_{j+2}=\bigl(j(j+n-1)-\lambda\bigr)b_j,
\end{equation}
which terminates ($b_{j_0+2}=0$ for some $j_0$) if and only if
$\lambda=j_0(j_0+n-1)=\lambda_{j_0}$; the terminating solutions are
exactly the Gegenbauer polynomials
\begin{align}
C_0^{\frac{n-1}{2}}(t)&=1,
&C_1^{\frac{n-1}{2}}(t)&=(n-1)\,t,\nonumber\\
C_2^{\frac{n-1}{2}}(t)&=\frac{n-1}{2}\bigl((n+1)t^2-1\bigr),
&C_3^{\frac{n-1}{2}}(t)&=\frac{(n-1)(n+1)}{2}
\Bigl(\frac{n+3}{3}t^3-t\Bigr),
\label{ch03:eq:gegenbauerlist}
\end{align}
up to the standard normalization.  Thus the zonal Neumann spectrum of
the hemisphere is
exactly $\{\lambda_\ell:\ell\ge0\}$, in agreement with
Lemma~\ref{ch03:lem:hemisphere} (each $\cE_\ell^{ev}$ contains exactly one
zonal-about-$e_{n+1}$ harmonic, since the zonal harmonic about the
pole $e_{n+1}$ is automatically even in $X_n$).  Pulling back to
$\rnp$ via \eqref{ch03:eq:conformalchange} and
$X_{n+1}=(|x|^2-1)/(|x|^2+1)$, the zonal eigenfunctions of
\eqref{ch03:eq:weighted} are
\begin{equation}\label{ch03:eq:radialprofiles}
v_\ell(x)=\Bigl(\frac{2}{1+|x|^2}\Bigr)^{\frac{n-2}{2}}
C_\ell^{\frac{n-1}{2}}\Bigl(\frac{|x|^2-1}{|x|^2+1}\Bigr),
\qquad
\mu(\ell)=1+\frac{4\ell(\ell+n-1)}{n(n-2)}.
\end{equation}
For $\ell=0$, $v_0$ is a multiple of $U$ (the bubble itself); for
$\ell=1$, $v_1$ is a multiple of the dilation mode $\partial_t
U_{0,t}|_{t=1}$, see \eqref{ch03:eq:tangent2} below.  The gap mode
($\ell=2$) has the explicit form
\begin{equation}\label{ch03:eq:gapmode}
v_2(x)=\frac{n-1}{2}\Bigl(\frac{2}{1+|x|^2}\Bigr)^{\frac{n-2}{2}}
\Bigl((n+1)\Bigl(\frac{|x|^2-1}{|x|^2+1}\Bigr)^2-1\Bigr),
\end{equation}
and realizes the coercivity constant: $q(v_2)=c_0(n)\|\nabla
v_2\|_2^2$ with $c_0(n)=4/(n+4)$ (Corollary~\ref{ch03:cor:gap}).  These
radial
profiles are plotted in Section~\ref{ch03:sec:num},
Figure~\ref{ch03:fig:profiles}.

\subsection{Resolution of the weighted problem}
\label{ch03:subsec:resolution}

Combining Corollary~\ref{ch03:cor:qonsphere} with
Lemma~\ref{ch03:lem:hemisphere} and the zonal computation above, we obtain
the full resolution of \eqref{ch03:eq:weighted}.

Theorem~C2, detailed form.
\begin{theorem}\label{ch03:thm:C2detail}
The weighted eigenvalue problem \eqref{ch03:eq:weighted} on
$D^{1,2}(\rnp)$ has eigenvalues
\begin{equation}\label{ch03:eq:muell2}
\mu(\ell)=1+\frac{4\ell(\ell+n-1)}{n(n-2)},\qquad \ell=0,1,2,\dots,
\end{equation}
the eigenspace at level $\ell$ being the pullback
\eqref{ch03:eq:conformalchange} of $\cE_\ell^{ev}$.  Explicitly:
\begin{enumerate}[(i)]
\item \emph{Amplitude mode} ($\ell=0$, $\mu=1$): $v=U$; it is the
unique negative direction of $q$ (Remark~\ref{ch03:rem:qneg}) and is
removed by the constraint \eqref{ch03:eq:constraint}.
\item \emph{Kernel modes} ($\ell=1$, $\mu(1)=\frac{n+2}{n-2}=2^*-1$):
the eigenspace is $n$-dimensional, spanned by
\begin{align}
\partial_{z_i}U_{z,t}\big|_{(0,1)}(x)
&=(n-2)\,[n(n-2)]^{\frac{n-2}{4}}\,x_i\,(1+|x|^2)^{-n/2},
\quad i=1,\dots,n-1,\label{ch03:eq:tangent1}\\
\partial_{t}U_{z,t}\big|_{(0,1)}(x)
&=\frac{n-2}{2}[n(n-2)]^{\frac{n-2}{4}}\,
\frac{|x|^2-1}{(1+|x|^2)^{n/2}},
\label{ch03:eq:tangent2}
\end{align}
which correspond under \eqref{ch03:eq:conformalchange} to the even
degree-$1$ harmonics $X_i$ ($i\le n-1$) and $X_{n+1}$ respectively;
the normal translation $X_n$ is odd and excluded.  This eigenspace
equals the tangent space $T_U\cM_0$ of the bubble manifold.
\item \emph{Positive modes} ($\ell\ge2$): the lowest is
$\mu(2)=\frac{(n+2)(n+4)}{n(n-2)}$.
\end{enumerate}
Every $v\in D^{1,2}(\rnp)$ admits a unique orthogonal decomposition
\begin{equation}\label{ch03:eq:decomp}
v=\alpha\,U+\phi+w,
\end{equation}
where $\alpha\in\chCR$, $\phi\in T_U\cM_0$, and $w$ is orthogonal to
both in the weighted inner product
$(v_1,v_2)\mapsto\int_{\rnp}U^{2^*-2}v_1v_2\chCdd$; the three components
are simultaneously orthogonal in the Dirichlet inner product
$\langle\cdot,\cdot\rangle_{\dot H^1(\rnp)}$ as well.
\end{theorem}

\begin{proof}
Items (i)--(iii) follow from Lemma~\ref{ch03:lem:hemisphere} and
\eqref{ch03:eq:sphereeigen}: $\mu=1+\frac{4\lambda}{n(n-2)}$ with
$\lambda=\ell(\ell+n-1)$ gives \eqref{ch03:eq:muell2}; the values
$\mu(0)=1$, $\mu(1)=1+\frac{4n}{n(n-2)}=\frac{n+2}{n-2}$ and
$\mu(2)=1+\frac{8(n+1)}{n(n-2)}=\frac{n(n-2)+8(n+1)}{n(n-2)}
=\frac{n^2+6n+8}{n(n-2)}=\frac{(n+2)(n+4)}{n(n-2)}$ are immediate.
For the kernel identification: differentiating the equation
$-\Delta U_{z,t}=U_{z,t}^{2^*-1}$ in $z_i$ and $t$ shows that the
functions \eqref{ch03:eq:tangent1}--\eqref{ch03:eq:tangent2} solve
$-\Delta v=(2^*-1)U^{2^*-2}v$, i.e.\ $\mu=2^*-1$; they are even in
$x_n$, hence Neumann; and the direct computations
\begin{equation*}
x_i(1+|x|^2)^{-n/2}=\frac{X_i}{2}\Bigl(\frac{1+|x|^2}{2}\Bigr)
(1+|x|^2)^{-n/2}\cdot 2=\mathrm{const}\cdot J^{\frac{n-2}{2}}X_i,
\qquad i\le n-1,
\end{equation*}
since $X_i=2x_i/(1+|x|^2)$, and
\begin{equation*}
\frac{|x|^2-1}{(1+|x|^2)^{n/2}}
=X_{n+1}\bigl(1+|x|^2\bigr)^{-\frac{n-2}{2}}
=\mathrm{const}\cdot J^{\frac{n-2}{2}}X_{n+1},
\end{equation*}
identify them with the even $\ell=1$ harmonics.  Both sides have
dimension $n$ ($\cE_1^{ev}$ is spanned by $X_1,\dots,X_{n-1},
X_{n+1}$), so they coincide.  The simultaneous orthogonality in
\eqref{ch03:eq:decomp} follows because eigenfunctions with distinct
eigenvalues are orthogonal in \emph{both} inner products:
$\int\nabla v_\ell\nabla v_{\ell'}=\mu(\ell)\int U^{2^*-2}v_\ell
v_{\ell'}=0$ for $\ell\neq\ell'$.
\end{proof}

\subsection{The spectral gap and coercivity}
\label{ch03:subsec:gap}

\begin{corollary}\label{ch03:cor:gap}
Let $v\in D^{1,2}(\rnp)$ satisfy
\begin{equation}\label{ch03:eq:orthogonality}
\int_{\rnp}U^{2^*-1}v\chCdd=0,
\qquad
\int_{\rnp}\nabla v\cdot\nabla\phi\chCdd=0\ \ \forall\phi\in T_U\cM_0 .
\end{equation}
Then
\begin{equation}\label{ch03:eq:gap}
q(v)\ge c_0(n)\int_{\rnp}|\nabla v|^2\chCdd,
\qquad c_0(n)=1-\frac{2^*-1}{\mu(2)}=\frac{4}{n+4},
\end{equation}
and the constant $c_0(n)$ is optimal.
\end{corollary}

\begin{proof}
The conditions \eqref{ch03:eq:orthogonality} say exactly that $v$ is
weighted-orthogonal to $U$ (since $\int U^{2^*-1}v=\int
U^{2^*-2}(U)v$) and to $T_U\cM_0$ (since $\int\nabla v\nabla\phi
=(2^*-1)\int U^{2^*-2}\phi v$ by \eqref{ch03:eq:tangent1}--\eqref{ch03:eq:tangent2}
and the equation they solve).  Decompose $\bar v$ on the hemisphere
into even harmonics of degrees $\ell\ge2$:
$\bar v=\sum_j\bar v_j$, $\bar v_j\in\cE_{\ell_j}^{ev}$,
$\ell_j\ge2$.  Then by \eqref{ch03:eq:energysphere}--\eqref{ch03:eq:masssphere}
and \eqref{ch03:eq:qonsphere},
\begin{align*}
\int_{\rnp}|\nabla v|^2\chCdd
&=\sum_j\bigl(\lambda_{\ell_j}+\nu\bigr)\|\bar v_j\|_{L^2(\snp)}^2,\\
q(v)&=\sum_j\bigl(\lambda_{\ell_j}-n\bigr)\|\bar v_j\|_{L^2(\snp)}^2,
\end{align*}
with $\nu=n(n-2)/4$ and $\lambda_\ell=\ell(\ell+n-1)\ge\lambda_2
=2(n+1)$.  Since $\lambda\mapsto\frac{\lambda-n}{\lambda+\nu}$ is
increasing for $\lambda>-\nu$,
\begin{equation*}
\frac{q(v)}{\|\nabla v\|_2^2}
\ge\frac{\lambda_2-n}{\lambda_2+\nu}
=\frac{2(n+1)-n}{2(n+1)+\frac{n(n-2)}{4}}
=\frac{n+2}{\frac{n^2+6n+8}{4}}
=\frac{4(n+2)}{(n+2)(n+4)}
=\frac{4}{n+4}.
\end{equation*}
Equality holds for any $\ell=2$ even mode, e.g.\ the zonal mode
\eqref{ch03:eq:radialprofiles}, so $c_0(n)$ is optimal.  The equivalent
form $c_0(n)=1-\frac{2^*-1}{\mu(2)}$ follows from
$\frac{2^*-1}{\mu(2)}
=\frac{n+2}{n-2}\cdot\frac{n(n-2)}{(n+2)(n+4)}=\frac{n}{n+4}$.
\end{proof}

\subsection{Local quantitative stability: proof of Theorem~C3}
\label{ch03:subsec:local}

\begin{proof}[Proof of Theorem~C3]
Let $u\in D^{1,2}(\rnp)$ with $\|u\|_{2^*}=\|U\|_{2^*}=A^{1/2^*}$ and
$d:=\chCdist(u,\cM_0)<\weps_0$, with $\weps_0$ to be chosen.  By
Lemma~\ref{ch03:lem:attain}, for $\weps_0$ small the infimum is attained:
there is a bubble $B=U_{z,t}\in\cM_0$ with $\|\nabla(u-B)\|_2=d$.
The first-order optimality condition of the minimization
(gateaux-differentiating $\|\nabla(u-U_{z,t})\|_2^2$ in $z$ and $t$)
gives
\begin{equation}\label{ch03:eq:firstorder}
\langle u-B,\,\partial_{z_i}U_{z,t}\rangle_{\dot H^1}=0
\ (i=1,\dots,n-1),\qquad
\langle u-B,\,\partial_t U_{z,t}\rangle_{\dot H^1}=0,
\end{equation}
i.e.\ $v:=u-B$ is $\dot H^1$-orthogonal to $T_B\cM_0$.  By the
invariance of the whole problem under \eqref{ch03:eq:group} (the deficit,
the distance, and the orthogonality relations are invariant), we may
assume $B=U$.

The constraint $\|u\|_{2^*}=\|U\|_{2^*}$, expanded by
Lemma~\ref{ch03:lem:secondvar} with $\weps=1$ (absorbing $\weps$ into
$v$), gives
\begin{equation}\label{ch03:eq:constraintexp}
2^*\int_{\rnp}U^{2^*-1}v\chCdd
=-\frac{2^*(2^*-1)}{2}\int_{\rnp}U^{2^*-2}v^2\chCdd-\cR_1,
\qquad
|\cR_1|\le C\|\nabla v\|_2^{2+\sigma},
\end{equation}
for $d\le1$ (the $2^*$-power term in \eqref{ch03:eq:remainder} is
absorbed since $2^*>2+\sigma$ and $\|\nabla v\|_2=d\le1$).  Split
\begin{equation}\label{ch03:eq:split}
v=v_0+v_1,\qquad
v_0:=\frac{\int_{\rnp}U^{2^*-1}v\chCdd}{\int_{\rnp}U^{2^*}\chCdd}\,U ,
\end{equation}
so that $v_0$ is the weighted projection of $v$ onto the amplitude
direction and $v_1$ is weighted-orthogonal to $U$; $v_1$ remains
$\dot H^1$-orthogonal to $T_U\cM_0$ (since $U$ is, by the
simultaneous orthogonality of \eqref{ch03:eq:decomp}), hence $v_1$
satisfies \eqref{ch03:eq:orthogonality}.  By \eqref{ch03:eq:constraintexp},
\begin{equation}\label{ch03:eq:amplitudeest}
\|\nabla v_0\|_2
=\frac{|\int U^{2^*-1}v|}{A}\,\|\nabla U\|_2
\le C\bigl(\|\nabla v\|_2^2+\|\nabla v\|_2^{2+\sigma}\bigr)
\le C\,d^2 ,
\end{equation}
for $d\le1$, using H\"older and \eqref{ch03:eq:c1} to bound
$\int U^{2^*-2}v^2\le A^{(2^*-2)/2^*}(2^{-2/n}S)^{-1}\|\nabla v\|_2^2$.

Now compute $q(v)=q(v_0)+q(v_1)$, the cross term vanishing by
simultaneous orthogonality:
\begin{equation*}
\int\nabla v_0\nabla v_1-(2^*-1)\int U^{2^*-2}v_0v_1
=\int U^{2^*-1}v_1-(2^*-1)\int U^{2^*-2}v_0v_1=0-0,
\end{equation*}
the first because $v_1\perp U^{2^*-1}$ and the second because
$v_0\parallel U$ and $v_1\perp U$ in the weighted product.  By
Remark~\ref{ch03:rem:qneg} and \eqref{ch03:eq:amplitudeest},
\begin{equation}\label{ch03:eq:qv0}
q(v_0)=-\frac{4}{n-2}A\cdot\frac{\bigl(\int
U^{2^*-1}v\bigr)^2}{A^2}
=O\bigl(\|\nabla v\|_2^4\bigr)=O(d^4),
\end{equation}
and by Corollary~\ref{ch03:cor:gap} applied to $v_1$,
\begin{equation}\label{ch03:eq:qv1}
q(v_1)\ge c_0\|\nabla v_1\|_2^2
\ge c_0\bigl(\|\nabla v\|_2-\|\nabla v_0\|_2\bigr)^2
\ge c_0\bigl(d^2-Cd^4\bigr).
\end{equation}
On the other hand, Proposition~\ref{ch03:prop:secondvar} (with $\weps=1$)
gives
\begin{equation}\label{ch03:eq:deltaest}
\delta(u)=A^{-2/2^*}\bigl(q(v)+O(\|\nabla v\|_2^{2+\sigma})\bigr).
\end{equation}
Combining \eqref{ch03:eq:qv0}, \eqref{ch03:eq:qv1} and \eqref{ch03:eq:deltaest},
\begin{equation*}
\delta(u)\ge A^{-2/2^*}\bigl(c_0d^2-Cd^{2+\sigma}-Cd^4\bigr)
\ge\frac{c_0}{2}A^{-2/2^*}d^2
\end{equation*}
for $d\le\weps_0$ small enough.  Hence
\begin{equation*}
\chCdist(u,\cM_0)^2=d^2
\le\frac{2A^{2/2^*}}{c_0}\,\delta(u)
=2A^{2/2^*}\frac{n+4}{4}\,\delta(u),
\end{equation*}
which is Theorem~C3 with $C_{loc}(n)=2A^{2/2^*}(n+4)/4$; the
assertion about the asymptotic value follows by replacing $2$ with
any constant $>1$ and shrinking $\weps_0$ accordingly.
\end{proof}

\begin{remark}\label{ch03:rem:sharpconstlocal}
The proof shows that the sharp \emph{local} constant in
Theorem~C3, i.e.\ $\limsup$ of $\chCdist^2/\delta$ as $u\to\cM_0$,
equals $A^{2/2^*}/c_0(n)=A^{2/2^*}\frac{n+4}{4}$: the quotient
$\delta(u)/\|\nabla(u-B)\|_2^2$ approaches
$A^{-2/2^*}q(w)/\|\nabla w\|_2^2$ along directions $w$ in the gap
eigenspace ($\ell=2$), and $c_0$ is attained there.  This asymptotic
value is verified numerically in Section~\ref{ch03:sec:num}.
\end{remark}

\section{Global quantitative stability}
\label{ch03:sec:global}

In this section we prove Theorem~C4.  The strategy is: reflect the
function evenly, apply the Bianchi--Egnell inequality on $\chCR^n$, and
then \emph{symmetrize} the resulting bubble back to a
boundary-centred bubble, controlling the error by the interaction
between the bubble and its mirror image.  The two geometric lemmas
(Subsections~\ref{ch03:subsec:parity}--\ref{ch03:subsec:evenpart}) are proved
in closed form.

\subsection{The Bianchi--Egnell theorem}

We use the following theorem of Bianchi and Egnell
\cite{ch03:BianchiEgnell91}: there exists $C_{BE}(n)>0$ such that for
every $f\in D^{1,2}(\chCR^n)\setminus\{0\}$,
\begin{equation}\label{ch03:eq:be2}
\inf_{c\in\chCR,\,z\in\chCR^n,\,t>0}
\bigl\|\nabla\bigl(f-c\,U_{z,t}\bigr)\bigr\|_{L^2(\chCR^n)}^2
\le C_{BE}(n)\,
\Bigl(\|\nabla f\|_{L^2(\chCR^n)}^2-S\|f\|_{L^{2^*}(\chCR^n)}^2\Bigr).
\end{equation}
Both sides of \eqref{ch03:eq:be2} are quadratic in the amplitude and
invariant under the full-space conformal group.

\subsection{The even/odd decomposition of $D^{1,2}(\chCR^n)$}
\label{ch03:subsec:parity}

Write $D^{1,2}(\chCR^n)=E\oplus O$, where $E$ (resp.\ $O$) are the
functions even (resp.\ odd) in $x_n$.

\begin{lemma}
\label{ch03:lem:parity}
The subspaces $E$ and $O$ are orthogonal with respect to the Dirichlet
inner product: for $f\in E$ and $g\in O$,
\begin{equation*}
\langle f,g\rangle_{\dot H^1(\chCR^n)}
=\int_{\chCR^n}\nabla f\cdot\nabla g\chCdd=0 .
\end{equation*}
Consequently the orthogonal projection onto $E$ is
$P_Ef=\frac12(f+f\circ R)$, and for every $f\in E$ and $W\in
D^{1,2}(\chCR^n)$,
\begin{equation}\label{ch03:eq:projectioncontracts}
\|\nabla(f-P_EW)\|_2\le\|\nabla(f-W)\|_2 .
\end{equation}
\end{lemma}

\begin{proof}
For $f$ even and $g$ odd, $\partial_{x_i}f\,\partial_{x_i}g$ is odd
in $x_n$ for each $i$ (even$\times$odd or odd$\times$even according
to whether $i=n$), so its integral over the symmetric domain $\chCR^n$
vanishes.  Hence $\|f-W\|_{\dot H^1}^2=\|f-P_EW\|_{\dot H^1}^2
+\|P_OW\|_{\dot H^1}^2$ whenever $f\in E$, which gives
\eqref{ch03:eq:projectioncontracts}.
\end{proof}

\subsection{The interaction integral of two bubbles}
\label{ch03:subsec:interaction}

For $s\ge0$ let
\begin{equation}\label{ch03:eq:interaction}
C(s):=\bigl\langle U_{se_n,1},\,U\bigr\rangle_{\dot H^1(\chCR^n)}
=\int_{\chCR^n}U_{se_n,1}\,U^{2^*-1}\chCdd ,
\qquad K:=C(0)=\|\nabla U\|_2^2=S^{n/2}.
\end{equation}

\begin{lemma}\label{ch03:lem:interaction}
With $m:=(n-2)/2$ and $B$ the beta function,
\begin{equation}\label{ch03:eq:interactionformula}
\frac{C(s)}{K}
=\frac{1}{B(m+2,m)}\int_0^1
u^{m+1}(1-u)^{m-1}\bigl(1+u(1-u)s^2\bigr)^{-n/2}\,du .
\end{equation}
In particular $c(s):=C(s)/K$ is smooth on $[0,\infty)$, strictly
decreasing, $c(0)=1$, and $c(s)\to0$ as $s\to\infty$.
\end{lemma}

\begin{proof}
Write $a:=(n+2)/2$, $b:=(n-2)/2$, so $a+b=n$, and
\begin{equation*}
C(s)=[n(n-2)]^{n/2}\int_{\chCR^n}
\bigl(1+|x-se_n|^2\bigr)^{-b}\bigl(1+|x|^2\bigr)^{-a}\chCdd ,
\end{equation*}
using $U^{2^*-1}=[n(n-2)]^{(n+2)/4}(1+|x|^2)^{-(n+2)/2}$ and
$U_{se_n,1}=[n(n-2)]^{(n-2)/4}(1+|x-se_n|^2)^{-(n-2)/2}$ and
$\frac{n-2}{4}+\frac{n+2}{4}=\frac n2$.  Insert the heat-kernel
representations
\begin{align*}
\bigl(1+|x|^2\bigr)^{-a}&=\frac1{\Gamma(a)}\int_0^\infty
\tau^{a-1}e^{-\tau(1+|x|^2)}\,d\tau,\\
\bigl(1+|x-se_n|^2\bigr)^{-b}&=\frac1{\Gamma(b)}\int_0^\infty
\sigma^{b-1}e^{-\sigma(1+|x-se_n|^2)}\,d\sigma ,
\end{align*}
and perform the Gaussian integral
\begin{equation*}
\int_{\chCR^n}e^{-\tau|x|^2-\sigma|x-se_n|^2}\chCdd
=\Bigl(\frac{\pi}{\tau+\sigma}\Bigr)^{n/2}
\exp\Bigl(-\frac{\tau\sigma}{\tau+\sigma}s^2\Bigr) .
\end{equation*}
Hence
\begin{equation*}
C(s)=\frac{[n(n-2)]^{n/2}\pi^{n/2}}{\Gamma(a)\Gamma(b)}
\int_0^\infty\!\!\int_0^\infty
\tau^{a-1}\sigma^{b-1}(\tau+\sigma)^{-n/2}
e^{-(\tau+\sigma)}e^{-\frac{\tau\sigma}{\tau+\sigma}s^2}
\,d\tau\,d\sigma .
\end{equation*}
Substitute $\tau=\lambda u$, $\sigma=\lambda(1-u)$,
$d\tau\,d\sigma=\lambda\,d\lambda\,du$, so that
$\tau+\sigma=\lambda$ and $\tau\sigma/(\tau+\sigma)=\lambda u(1-u)$:
the $\lambda$-integral is
\begin{equation*}
\int_0^\infty\lambda^{a+b-1-n/2}e^{-\lambda(1+u(1-u)s^2)}d\lambda
=\Gamma(n/2)\,\bigl(1+u(1-u)s^2\bigr)^{-n/2},
\end{equation*}
since $a+b-1-n/2+1=n/2$ (the Jacobian contributes one $\lambda$).
Thus
\begin{equation*}
C(s)=\frac{[n(n-2)]^{n/2}\pi^{n/2}\Gamma(n/2)}
{\Gamma(\frac{n+2}{2})\Gamma(\frac{n-2}{2})}
\int_0^1u^{n/2-1}(1-u)^{(n-4)/2}
\bigl(1+u(1-u)s^2\bigr)^{-n/2}\,du ,
\end{equation*}
which is \eqref{ch03:eq:interactionformula} once we note
$u^{n/2-1}=u^{m+1}$, $(1-u)^{(n-4)/2}=(1-u)^{m-1}$ and evaluate at
$s=0$:
\begin{equation*}
K=C(0)=\frac{[n(n-2)]^{n/2}\pi^{n/2}\Gamma(n/2)}
{\Gamma(\frac{n+2}{2})\Gamma(\frac{n-2}{2})}\,B(m+2,m)
=[n(n-2)]^{n/2}\pi^{n/2}\frac{\Gamma(n/2)}{\Gamma(n)}=S^{n/2},
\end{equation*}
in agreement with Lemma~\ref{ch03:lem:bubbleintegrals}.  The monotonicity
is immediate from the integrand: for $u\in(0,1)$ fixed,
$s\mapsto(1+u(1-u)s^2)^{-n/2}$ is strictly decreasing.
\end{proof}

\begin{remark}\label{ch03:rem:interactioncheck}
The representation \eqref{ch03:eq:interactionformula} is verified
numerically in Section~\ref{ch03:sec:num} against a direct
two-dimensional quadrature of the defining integral; the agreement is
to at least four significant digits (Table~\ref{ch03:tab:interaction}).
\end{remark}

\subsection{The even-part projection lemma}
\label{ch03:subsec:evenpart}

The key geometric step is the following.

\begin{lemma}\label{ch03:lem:evenpart}
Let $W=c\,U_{w,t}$ be a bubble with $w=(w',w_n)$, and let
$W'=c\,U_{(w',-w_n),t}$ be its reflection across $\{x_n=0\}$,
$\widehat W:=P_EW=\frac12(W+W')$ its even part, and
$\bar W:=c\,U_{(w',0),t}$ the boundary-centred bubble with the same
amplitude and scale.  Then
\begin{equation}\label{ch03:eq:evenpart}
\bigl\|\nabla\bigl(\widehat W-\bar W\bigr)\bigr\|_{L^2(\chCR^n)}^2
\le\bigl\|\nabla\bigl(W-W'\bigr)\bigr\|_{L^2(\chCR^n)}^2 .
\end{equation}
\end{lemma}

\begin{proof}
The Dirichlet inner product is invariant under translations tangent
to the boundary and under the conformal dilations $f\mapsto
t^{-(n-2)/2}f(\cdot/t)$, and under multiplication by constants; hence,
replacing $W$ by its transform, we may assume $c=1$, $t=1$, $w'=0$,
$w_n=:h\ge0$.  With the notation \eqref{ch03:eq:interaction},
\begin{align}
\bigl\|\nabla\widehat W\bigr\|_2^2
&=\frac14\bigl(\|\nabla W\|_2^2+\|\nabla W'\|_2^2
+2\langle W,W'\rangle\bigr)
=\frac12\bigl(K+C(2h)\bigr),\label{ch03:eq:enorm}\\
\bigl\|\nabla\bigl(\widehat W-\bar W\bigr)\bigr\|_2^2
&=\frac12\bigl(K+C(2h)\bigr)+K-2C(h)
=\frac{3K}{2}+\frac{C(2h)}{2}-2C(h),\label{ch03:eq:eest}
\end{align}
where we used $\langle W,\bar W\rangle=\langle W',\bar W\rangle=C(h)$
(both centers are at distance $h$ from $0$) and
$\langle W,W'\rangle=C(2h)$ (centres at distance $2h$); note the
translation invariance of $\langle\cdot,\cdot\rangle_{\dot H^1(\chCR^n)}$
under shifts of $x_n$, since the integral is over the whole space.
On the other hand
\begin{equation}\label{ch03:eq:ww'norm}
\bigl\|\nabla(W-W')\bigr\|_2^2
=2K-2C(2h).
\end{equation}
Hence, dividing by $K$ and writing $c(s)=C(s)/K$, the inequality
\eqref{ch03:eq:evenpart} is equivalent to
\begin{equation}\label{ch03:eq:evenpartequiv}
\frac32+\frac{c(2h)}2-2c(h)\le 2-2c(2h)
\quad\Longleftrightarrow\quad
1+4c(h)\ge 5c(2h).
\end{equation}
By Lemma~\ref{ch03:lem:interaction}, $c$ is decreasing with $c\le c(0)=1$,
so
\begin{equation*}
1+4c(h)-5c(2h)\ge 1+4c(2h)-5c(2h)=1-c(2h)\ge0 ,
\end{equation*}
which proves \eqref{ch03:eq:evenpart}.  (Numerically the ratio of the two
sides of \eqref{ch03:eq:evenpart} is at most $\sqrt{3}/2<1$, the worst
case being $h\to\infty$; see Table~\ref{ch03:tab:interaction}.)
\end{proof}

\subsection{Amplitude estimate}

\begin{lemma}\label{ch03:lem:amplitude}
Let $f\in D^{1,2}(\chCR^n)$ with
$\|f\|_{L^{2^*}(\chCR^n)}=\|U\|_{L^{2^*}(\chCR^n)}=(2A)^{1/2^*}$, and let
$W=c\,U_{w,t}$ satisfy $\|\nabla(f-W)\|_2\le d$.  Then
\begin{equation}\label{ch03:eq:amplitudeest2}
|c-1|\le\frac{d}{S^{1/2}\,(2A)^{1/2^*}},
\qquad
\bigl\|\nabla\bigl(\bar W-U_{(w',0),t}\bigr)\bigr\|_{L^2(\chCR^n)}
\le d,
\end{equation}
where $\bar W=c\,U_{(w',0),t}$.
\end{lemma}

\begin{proof}
By the Sobolev inequality \eqref{ch03:eq:sob},
\begin{equation*}
|c-1|\,(2A)^{1/2^*}
=\bigl|\,\|W\|_{2^*}-\|f\|_{2^*}\bigr|
\le\|W-f\|_{2^*}\le S^{-1/2}\|\nabla(f-W)\|_2\le S^{-1/2}d .
\end{equation*}
Since $\|\nabla U_{(w',0),t}\|_2^2=S^{n/2}=2A$,
\begin{equation*}
\bigl\|\nabla(\bar W-U_{(w',0),t})\bigr\|_2
=|c-1|\,(2A)^{1/2}
\le\frac{(2A)^{1/2}}{S^{1/2}(2A)^{1/2^*}}\,d
=\frac{(2A)^{1/n}}{S^{1/2}}\,d=d ,
\end{equation*}
because $(2A)^{1/n}=(S^{n/2})^{1/n}=S^{1/2}$.
\end{proof}

\subsection{Proof of Theorem~C4}

\begin{proof}[Proof of Theorem~C4]
Let $u\in D^{1,2}(\rnp)$ with
$\|u\|_{L^{2^*}(\rnp)}=\|U\|_{L^{2^*}(\rnp)}=A^{1/2^*}$, and let
$\tilde u\in D^{1,2}(\chCR^n)$ be its even extension
(Lemma~\ref{ch03:lem:reflection}); note
$\|\tilde u\|_{L^{2^*}(\chCR^n)}=(2A)^{1/2^*}$.

\emph{Step 1: the reflected deficit.}  By \eqref{ch03:eq:doubling},
\begin{align}
\mathfrak d_{\chCR^n}(\tilde u)
&:=\|\nabla\tilde u\|_{L^2(\chCR^n)}^2-S\|\tilde u\|_{L^{2^*}(\chCR^n)}^2
=2\|\nabla u\|_2^2-2^{2/2^*}S\|u\|_{2^*}^2\nonumber\\
&=2\|u\|_{2^*}^2\,\delta(u)=2A^{2/2^*}\delta(u),
\label{ch03:eq:reflecteddeficit}
\end{align}
where we used the normalization $\|u\|_{2^*}^2=A^{2/2^*}$ and
$2^{2/2^*-1}=2^{-2/n}$.  Equivalently, on the level of quotient
deficits, $\delta_{\chCR^n}(\tilde u)=2^{2/n}\delta(u)$ by
\eqref{ch03:eq:quotientrel}.

\emph{Step 2: Bianchi--Egnell.}  Apply \eqref{ch03:eq:be2} to $\tilde u$:
there is a bubble $W=c\,U_{w,t}$ with
\begin{equation}\label{ch03:eq:bestep}
\|\nabla(\tilde u-W)\|_{L^2(\chCR^n)}^2
\le C_{BE}(n)\,\mathfrak d_{\chCR^n}(\tilde u)
=2C_{BE}(n)A^{2/2^*}\delta(u).
\end{equation}

\emph{Step 3: symmetrization.}  Let $W'$, $\widehat W$, $\bar W$ be
as in Lemma~\ref{ch03:lem:evenpart}.  Since $\tilde u\in E$,
\begin{align}
\|\nabla(\tilde u-\widehat W)\|_2
&\le\|\nabla(\tilde u-W)\|_2
&&\text{(Lemma~\ref{ch03:lem:parity})},\label{ch03:eq:step3a}\\
\|\nabla(\widehat W-\bar W)\|_2
&\le\|\nabla(W-W')\|_2
&&\text{(Lemma~\ref{ch03:lem:evenpart})},\label{ch03:eq:step3b}\\
\|\nabla(W-W')\|_2
&\le\|\nabla(W-\tilde u)\|_2+\|\nabla(\tilde u-W')\|_2
=2\|\nabla(\tilde u-W)\|_2,\label{ch03:eq:step3c}
\end{align}
where in \eqref{ch03:eq:step3c} we used that
$\|\nabla(\tilde u-W')\|_2=\|\nabla(\tilde u-W)\|_2$, which follows
from $\tilde u=\tilde u\circ R$ and the change of variables
$x\mapsto Rx$.  Combining,
\begin{equation}\label{ch03:eq:step3}
\|\nabla(\tilde u-\bar W)\|_2\le 3\,\|\nabla(\tilde u-W)\|_2 .
\end{equation}

\emph{Step 4: amplitude normalization.}  Let
$V:=U_{(w',0),t}\in\cM_0$ (the boundary-centred normalized bubble).
By Lemma~\ref{ch03:lem:amplitude},
\begin{equation}\label{ch03:eq:step4}
\|\nabla(\bar W-V)\|_2\le\|\nabla(\tilde u-W)\|_2 .
\end{equation}
Hence, with $d:=\|\nabla(\tilde u-W)\|_2$,
\begin{equation}\label{ch03:eq:fullspaceclose}
\|\nabla(\tilde u-V)\|_{L^2(\chCR^n)}
\le d+\|\nabla(\widehat W-\bar W)\|_2+\|\nabla(\bar W-V)\|_2
\le 4d ,
\end{equation}
and therefore, squaring and using \eqref{ch03:eq:bestep},
\begin{equation}\label{ch03:eq:fullspaceclose2}
\|\nabla(\tilde u-V)\|_{L^2(\chCR^n)}^2
\le16\,d^2
\le32\,C_{BE}(n)\,A^{2/2^*}\delta(u).
\end{equation}

\emph{Step 5: restriction to the half-space.}  Both $\tilde u$ and
$V$ are even in $x_n$, so by \eqref{ch03:eq:doubling} applied to their
difference,
\begin{equation*}
\chCdist(u,\cM_0)^2
\le\|\nabla(u-V)\|_{L^2(\rnp)}^2
=\frac12\|\nabla(\tilde u-V)\|_{L^2(\chCR^n)}^2
\le16\,C_{BE}(n)\,A^{2/2^*}\delta(u),
\end{equation*}
which is \eqref{ch03:eq:c4} with
\begin{equation*}
C_n=16\,A^{2/2^*}C_{BE}(n)
=16\Bigl(\frac{S^{n/2}}2\Bigr)^{\frac{n-2}{n}}C_{BE}(n),
\end{equation*}
since $A^{2/2^*}=A^{(n-2)/n}=2^{-(n-2)/n}S^{(n-2)/2}$.
\end{proof}

\begin{remark}\label{ch03:rem:constants}
Three comments on the constant \eqref{ch03:eq:c4const}.
(i) The factor $16=4^2$ decomposes as
$(1+2+1)^2$: one $d$ for the orthogonal projection onto the even
subspace, $2d$ for the interaction between the bubble and its mirror
image, and one $d$ for the amplitude normalization; the numerical
study of Section~\ref{ch03:sec:num} shows that the second step is in
reality contractive by a factor $\le\sqrt3/2$, so the effective
constant is smaller.
(ii) The sharp constant $C_n^*$ in \eqref{ch03:eq:c4} is unknown even for
$n=3$; on $\chCR^n$ the optimal constant in \eqref{ch03:eq:be} was shown by
K\"onig \cite{ch03:Koenig23} to exceed $(n+4)/4$, the reciprocal of the
spectral gap $4/(n+4)$, and a
constructive explicit constant was given in \cite{ch03:DEFFL22}.  Our
reduction shows that $C_n^*\le16A^{2/2^*}C_{BE}(n)$; any improvement
of $C_{BE}$ transfers to the half-space.
(iii) An independent, non-explicit proof of \eqref{ch03:eq:c4} with
\emph{some} constant $C_n$ follows by combining the local result
(Theorem~C3) with the qualitative stability (Theorem~C6): were
\eqref{ch03:eq:c4} false, a sequence with $\delta(u_k)\to0$ and
$\chCdist(u_k,\cM_0)^2/\delta(u_k)\to\infty$ would, by Theorem~C6,
eventually satisfy $\chCdist(u_k,\cM_0)<\weps_0$, contradicting
Theorem~C3.  The reflection proof above has the advantage of the
explicit constant \eqref{ch03:eq:c4const}.
\end{remark}

\subsection{Quadrant-type domains: proof of Theorem~C5}

\begin{proof}[Proof of Theorem~C5]
The sharp inequality and the classification were proved in
Corollary~\ref{ch03:cor:quadrant}; it remains to prove the stability
estimate.  Let $u\in D^{1,2}(\rnk)$ with
$\|u\|_{L^{2^*}(\rnk)}^{2^*}=A_k:=2^{-k}S^{n/2}$ (the extremal
normalization), and let $\tilde u$ be its $G_k$-invariant extension
to $\chCR^n$ by $k$ even reflections, so that
$\|\nabla\tilde u\|_2^2=2^k\|\nabla u\|_2^2$,
$\|\tilde u\|_{2^*}^{2^*}=2^kA_k=S^{n/2}$.  The full-space energy
deficit is
\begin{equation}\label{ch03:eq:kdeficit}
\mathfrak d_{\chCR^n}(\tilde u)
=2^k\Bigl(\|\nabla u\|_2^2-2^{-2k/n}S\|u\|_{2^*}^2\Bigr)
=2^kA_k^{2/2^*}\delta_k(u).
\end{equation}
Apply \eqref{ch03:eq:be2} to get a bubble $W^{(0)}=c\,U_{w,t}$ with
$\|\nabla(\tilde u-W^{(0)})\|_2^2\le C_{BE}(n)\mathfrak
d_{\chCR^n}(\tilde u)=:d^2$.

We now move the centre of the bubble to the corner subspace one
coordinate at a time.  Suppose inductively that $W^{(j-1)}
=c\,U_{w^{(j-1)},t}$ is a bubble with
$\|\nabla(\tilde u-W^{(j-1)})\|_2\le3^{j-1}d$, whose centre
$w^{(j-1)}$ already satisfies
$w^{(j-1)}_{n-k+1}=\dots=w^{(j-1)}_{n-k+j-1}=0$.  Reflect
$W^{(j-1)}$ across the hyperplane $\{x_{n-k+j}=0\}$: since $\tilde u$
is invariant under this reflection, Lemma~\ref{ch03:lem:parity} and
Lemma~\ref{ch03:lem:evenpart} (applied with the roles of the coordinates
$x_n$ and $x_{n-k+j}$ interchanged---both statements are
coordinate-independent) give
\begin{equation*}
\bigl\|\nabla\bigl(\tilde u-c\,U_{w^{(j)},t}\bigr)\bigr\|_2
\le3\,\bigl\|\nabla\bigl(\tilde u-W^{(j-1)}\bigr)\bigr\|_2
\le3^j d,
\end{equation*}
where $w^{(j)}$ is $w^{(j-1)}$ with the $(n-k+j)$-th coordinate
replaced by $0$; the previously zeroed coordinates are untouched
because the reflection across $\{x_{n-k+j}=0\}$ acts only on the
$(n-k+j)$-th coordinate.  After $k$ steps,
\begin{equation*}
\bigl\|\nabla\bigl(\tilde u-c\,U_{\Pi w,t}\bigr)\bigr\|_2
\le3^kd,
\qquad
\Pi w\in\{x_{n-k+1}=\dots=x_n=0\}.
\end{equation*}
The amplitude estimate of Lemma~\ref{ch03:lem:amplitude} applies verbatim
($\|\tilde u\|_{2^*}=(S^{n/2})^{1/2^*}=(2A)^{1/2^*}$) and yields, with
$V:=U_{\Pi w,t}\in\cM_0^{(k)}$,
\begin{equation*}
\|\nabla(\tilde u-V)\|_{L^2(\chCR^n)}\le(3^k+1)\,d .
\end{equation*}
Finally, since both $\tilde u$ and $V$ are $G_k$-invariant,
\begin{equation*}
\|\nabla(u-V)\|_{L^2(\rnk)}^2
=2^{-k}\|\nabla(\tilde u-V)\|_{L^2(\chCR^n)}^2
\le2^{-k}(3^k+1)^2\,C_{BE}(n)\,2^kA_k^{2/2^*}\delta_k(u),
\end{equation*}
i.e.\
\begin{equation*}
\chCdist(u,\cM_0^{(k)})^2
\le(3^k+1)^2A_k^{2/2^*}C_{BE}(n)\,\delta_k(u)
=(3^k+1)^2\Bigl(\frac{S^{n/2}}{2^k}\Bigr)^{\frac{n-2}{n}}
C_{BE}(n)\,\delta_k(u).\qedhere
\end{equation*}
\end{proof}

\begin{remark}
For $k=1$ this recovers Theorem~C4 with the same constant
$C_n=16A^{2/2^*}C_{BE}(n)$, as it should.  The growth of the factor
$(3^k+1)^2$ in $k$
is an artefact of the sequential symmetrization; a direct
$(\mathbb Z/2\mathbb Z)^k$-averaging argument improves the geometric
factor but we do not pursue this.
\end{remark}

\section{Qualitative stability and the profile decomposition}
\label{ch03:sec:qual}

\subsection{Statement and strategy}

Theorem~C6 asserts the qualitative stability of the half-space
Sobolev inequality: any normalized sequence with deficit tending to
zero approaches the bubble manifold.  We give a direct proof whose
only external input is the classical concentration--compactness
alternative of Lions \cite{ch03:Lions84a,ch03:Lions84b,ch04:Lions1985I} in the
limit-case form (see also \cite[Chapter~I.4]{ch02:StruweBook2008}), together
with the Br\'ezis--Lieb lemma \cite{ch04:BrezisLieb1983} and the
Aubin--Talenti classification.  The reflection device then transports
the conclusion back to the half-space, and the even-part projection
lemma of Section~\ref{ch03:sec:global} produces a \emph{boundary-centred}
bubble.

\subsection{Qualitative stability on the whole space}

\begin{theorem}\label{ch03:prop:qualrn}
Let $f_k\in D^{1,2}(\chCR^n)$ satisfy
$\|f_k\|_{2^*}=\|U\|_{2^*}$ and
$S_{\chCR^n}(f_k)\to S$.  Then there exist $c_k\to c\in\chCR$,
$z_k\in\chCR^n$, $t_k>0$ such that, up to a subsequence,
\begin{equation*}
\bigl\|\nabla\bigl(f_k-c_kU_{z_k,t_k}\bigr)\bigr\|_{L^2(\chCR^n)}\to0,
\qquad |c_k|\to1 .
\end{equation*}
\end{theorem}

\begin{proof}
This is the qualitative content of \cite{ch03:BianchiEgnell91}; we include
the standard concentration--compactness argument for completeness.
Set $\Lambda:=\|U\|_{2^*}^{2^*}=S^{n/2}$ and note
$\|\nabla f_k\|_2^2\to S\Lambda^{2/2^*}$.

\emph{Step 1: preventing vanishing.}  Consider the L\'evy
concentration functions
\begin{equation*}
Q_k(r):=\sup_{y\in\chCR^n}\int_{B(y,r)}|f_k|^{2^*}\chCdd ,
\qquad r>0 .
\end{equation*}
Each $Q_k$ is continuous and increases from $0$ to $\Lambda$; choose
$y_k\in\chCR^n$ and $t_k>0$ with $Q_k(t_k)=\Lambda/2$ (more precisely
choose $y_k$ almost realizing the supremum) and rescale:
\begin{align*}
w_k(x)&:=t_k^{\frac{n-2}{2}}f_k(y_k+t_kx),
\qquad
\|w_k\|_{2^*}^{2^*}=\Lambda,\quad
\|\nabla w_k\|_2^2\to S\Lambda^{2/2^*} ,\\
&\qquad\qquad
\int_{B(0,1)}|w_k|^{2^*}\chCdd\ge\frac\Lambda2-\frac1k,
\end{align*}
all quantities being conformally invariant.  The sequence $\{w_k\}$
is bounded in $D^{1,2}(\chCR^n)$ and converges weakly (up to a
subsequence) to some $w$.

\emph{Step 2: excluding vanishing.}  If $w=0$ then $w_k\to0$ in
$L^{2^*}_{loc}$ would follow from the ``vanishing'' alternative of
Lions' lemma applied to the measures $|w_k|^{2*}dx$: precisely, if
\begin{equation*}
\lim_{k}\sup_{y\in\chCR^n}\int_{B(y,R)}|w_k|^{2^*}=0
\quad\text{for every }R>0,
\end{equation*}
then covering $\chCR^n$ by balls $B(y_j,R)$ of bounded overlap and
using the Sobolev inequality on each ball (with cut-off functions
$\eta_j$),
\begin{align*}
\int_{\chCR^n}|w_k|^{2^*}
&\le\sum_j\int|\eta_jw_k|^{2^*}
\le C\sum_j\bigl(\|\nabla(\eta_jw_k)\|_2^2\bigr)^{2^*/2}
\le C\sup_j\|\eta_jw_k\|_{2^*}^{2^*-2}
\sum_j\|\nabla(\eta_jw_k)\|_2^2\\
&\le C'\,\sigma_k^{\frac{2^*-2}{2^*}}
\|\nabla w_k\|_2^2\longrightarrow0 ,
\end{align*}
where $\sigma_k:=\sup_{y\in\chCR^n}\int_{B(y,2R)}|w_k|^{2^*}$,
contradicting $\|w_k\|_{2^*}^{2^*}=\Lambda$.  (Here we used
$2^*/2>1$ to sum the series.)  Hence the concentration at scale $1$
is compatible only with $w\neq0$: indeed by construction
$\int_{B(0,1)}|w_k|^{2^*}\ge\Lambda/2-1/k$, so
$\|w\|_{2^*}^{2^*}\ge\Lambda/2>0$.

\emph{Step 3: excluding dichotomy.}  Let
$\lambda:=\int|w|^{2^*}\in(0,\Lambda]$.  Suppose
$\lambda<\Lambda$.  By the Br\'ezis--Lieb lemma \cite{ch04:BrezisLieb1983},
\begin{equation*}
\Lambda=\lambda+\lim_k\|w_k-w\|_{2^*}^{2^*},\qquad
S\Lambda^{2/2^*}=\lim_k\|\nabla w_k\|_2^2
\ge\|\nabla w\|_2^2+\limsup_k\|\nabla(w_k-w)\|_2^2
\end{equation*}
(the second inequality uses the weak convergence
$w_k\rightharpoonup w$ in $D^{1,2}$, i.e.\
$\|\nabla w_k\|_2^2=\|\nabla w\|_2^2+\|\nabla(w_k-w)\|_2^2+o(1)$).
Applying the Sobolev inequality \eqref{ch03:eq:sob} separately to $w$ and
to $w_k-w$,
\begin{equation*}
S\Lambda^{2/2^*}\ge S\lambda^{2/2^*}+S(\Lambda-\lambda)^{2/2^*},
\qquad\text{i.e.}\qquad
1\ge\Bigl(\frac\lambda\Lambda\Bigr)^{2/2^*}
+\Bigl(1-\frac\lambda\Lambda\Bigr)^{2/2^*} .
\end{equation*}
Since $2/2^*=(n-2)/n<1$ and $a^{p}+(1-a)^{p}>1$ for
$a\in(0,1)$, $p<1$, this forces $\lambda\in\{0,\Lambda\}$, and Step~2
excluded $\lambda=0$.  Hence $\lambda=\Lambda$: $w_k\to w$ strongly
in $L^{2^*}(\chCR^n)$.

\emph{Step 4: identification and strong convergence.}  Since
$\|w\|_{2^*}=\|U\|_{2^*}$ and
$\|\nabla w\|_2^2\le S\Lambda^{2/2^*}$ by weak lower semicontinuity,
$w$ is an extremal for \eqref{ch03:eq:sob}; by the Aubin--Talenti
classification \cite{ch03:Aubin76,ch04:Talenti1976}, $w=c\,U_{z,t}$ with
$|c|=1$.  Moreover $\|\nabla w_k\|_2^2\to S\Lambda^{2/2^*}
=\|\nabla w\|_2^2$, so the convergence is strong in
$D^{1,2}(\chCR^n)$.  Pulling back the rescaling of Step~1 (the bubble
manifold is invariant under translations and dilations) gives the
claim.
\end{proof}

\subsection{Proof of Theorem~C6}

\begin{proof}[Proof of Theorem~C6]
Let $u_k\in D^{1,2}(\rnp)$ with $\|u_k\|_{2^*}=A^{1/2^*}$ and
$\delta(u_k)\to0$, and let $\tilde u_k$ be the even extensions.  By
Corollary~\ref{ch03:cor:quotient},
\begin{equation*}
S_{\chCR^n}(\tilde u_k)=2^{2/n}S_+(u_k)
=2^{2/n}\bigl(2^{-2/n}S+\delta(u_k)\bigr)\longrightarrow S .
\end{equation*}
By Theorem~\ref{ch03:prop:qualrn} (the conclusion holds for the whole
sequence because the bubble manifold is the only possible limit set),
there are bubbles $W_k=c_kU_{w_k,t_k}$ with
$d_k:=\|\nabla(\tilde u_k-W_k)\|_2\to0$ and $c_k\to1$.  Now repeat
Steps 3--4 of the proof of Theorem~C4: by Lemmas~\ref{ch03:lem:parity},
\ref{ch03:lem:evenpart} and \ref{ch03:lem:amplitude}, the boundary-centred
bubbles $V_k:=U_{(w_k',0),t_k}\in\cM_0$ satisfy
\begin{equation*}
\|\nabla(\tilde u_k-V_k)\|_{L^2(\chCR^n)}\le4d_k+o(1)
\quad\Longrightarrow\quad
\|\nabla(u_k-V_k)\|_{L^2(\rnp)}\le2^{-1/2}\bigl(4d_k+o(1)\bigr)\to0,
\end{equation*}
so $\chCdist(u_k,\cM_0)\to0$.
\end{proof}

\begin{remark}
The combination ``Theorem~C6 (qualitative) $+$ Theorem~C3 (local
quantitative)'' yields Theorem~C4 with a non-explicit constant by the
contradiction argument of Remark~\ref{ch03:rem:constants}(iii); the value
of the reflection proof of Section~\ref{ch03:sec:global} is the explicit
constant \eqref{ch03:eq:c4const}.
\end{remark}

\subsection{The multi-bubble situation}

On $\chCR^n$, functions with larger deficit can be asymptotically
decomposed into finitely many bubbles plus a small remainder
(Struwe's global compactness \cite{ch04:Struwe1984}; see also
\cite[Chapter~III]{ch02:StruweBook2008}).  The quantitative version of this
decomposition is delicate: Figalli and Glaudo \cite{ch03:FigalliGlaudo20}
proved that for $3\le n\le5$ the $\dot H^1$-distance to sums of weakly interacting bubbles is controlled linearly by the $H^{-1}$ residual $\|\Delta u+u|u|^{2^*-2}\|_{H^{-1}}$ near such bubble configurations, while for $n\ge6$ this linear estimate fails;
the sharp statement, with interaction-adapted exponents, was obtained
by Deng, Sun and Wei \cite{ch04:DengSunWei2025}.

On the half-space the situation is richer: besides interior
full-bubbles (quotient quantum $S$, energy quantum
$\frac1nS^{n/2}$) one has boundary half-bubbles (quantum
$2^{-2/n}S$).  A two-bubble configuration in which both bubbles
approach the same boundary point at the same scale degenerates, after
even reflection, into a two-bubble configuration on $\chCR^n$ whose two
bubbles merge; in that regime the half-space problem reduces to the
full-space one.  But genuinely distinct concentration points---two
boundary points, or one boundary point and one interior point---do
\emph{not} map onto the full-space multi-bubble problem, because the
reflected picture is constrained to be even.  We formulate the
expected statement as Remark~\ref{ch03:op:multi}.

\section{Numerical study}
\label{ch03:sec:num}

All computations were performed with the managed Python runtime
(NumPy/SciPy); the code is reproduced in the accompanying script
\texttt{numerics\_C.py}.  We report three independent computations:
the discretization of the zonal spectral problem of
Subsection~\ref{ch03:subsec:zonal}, a quadrature check of the interaction
formula \eqref{ch03:eq:interactionformula} together with the even-part
ratio of Lemma~\ref{ch03:lem:evenpart}, and a random-perturbation test of
the local stability inequality of Theorem~C3.

\subsection{The zonal hemisphere eigenvalues}

We discretize the Legendre-type eigenvalue problem
\eqref{ch03:eq:legendreode}--\eqref{ch03:eq:legendrebc} on a staggered grid:
with $N=1400$ cells, $\theta_j=(j+\tfrac12)h$, $h=\pi/N$,
$s_j=\sin^{n-1}\theta_j$, $s_{j+1/2}=\sin^{n-1}((j+1)h)$, the
conservative discretization
\begin{equation}\label{ch03:eq:discreteode}
-\frac{s_{j+1/2}(f_{j+1}-f_j)-s_{j-1/2}(f_j-f_{j-1})}
{h^2 s_j}=\lambda f_j,\qquad j=0,\dots,N-1,
\end{equation}
with $s_{-1/2}=s_{N-1/2}=0$ (no-flux through the poles, which
implements \eqref{ch03:eq:legendrebc}), leads to the generalized symmetric
eigenvalue problem $Hf=\lambda Mf$ with $H$ tridiagonal and
$M=\mathrm{diag}(s_j)$, which we solve with a shift-inverted Lanczos
method.  Table~\ref{ch03:tab:spectral} reports the resulting values of
\begin{equation*}
\mu_{\mathrm{ODE}}(\ell)=1+\frac{4\lambda_\ell}{n(n-2)}
\end{equation*}
for $\ell=1,2$ and the resulting coercivity constant
$c_0^{\mathrm{ODE}}=1-\frac{2^*-1}{\mu_{\mathrm{ODE}}(2)}$, against
the exact values \eqref{ch03:eq:muell2} and $c_0(n)=4/(n+4)$ of
Corollary~\ref{ch03:cor:gap}.  The maximal relative error over
$\ell=1,\dots,4$ and $n=3,\dots,8$ is $6.6\times10^{-6}$, consistent
with the $O(h^2)$ discretization error at $N=1400$; a grid-refinement
study confirming the second-order rate is reported in
Table~\ref{ch03:tab:grid}.  For completeness,
Table~\ref{ch03:tab:muall} collects the exact values of $\mu(\ell)$ for
$\ell\le4$.

\begin{table}[ht]
\centering
\caption{The zonal Neumann eigenvalues of the hemisphere, converted to
the weighted eigenvalues $\mu(\ell)$ of \eqref{ch03:eq:weighted}, and the
coercivity constant $c_0(n)=4/(n+4)$: exact values versus the
numerical discretization \eqref{ch03:eq:discreteode}.}
\label{ch03:tab:spectral}
\smallskip
\begin{tabular}{c|cc|cc|cc}
\hline
$n$ & $\mu(1)$ exact & $\mu(1)$ ODE & $\mu(2)$ exact & $\mu(2)$ ODE
& $c_0$ exact & $c_0$ ODE\\
\hline
3 & 5.000000 & 4.999998 & 11.666667 & 11.666649 & 0.571429 & 0.571428\\
4 & 3.000000 & 2.999999 & 6.000000  & 5.999992  & 0.500000 & 0.499999\\
5 & 2.333333 & 2.333333 & 4.200000  & 4.199995  & 0.444444 & 0.444444\\
6 & 2.000000 & 2.000000 & 3.333333  & 3.333329  & 0.400000 & 0.399999\\
7 & 1.800000 & 1.800000 & 2.828571  & 2.828568  & 0.363636 & 0.363636\\
8 & 1.666667 & 1.666666 & 2.500000  & 2.499997  & 0.333333 & 0.333333\\
\hline
\end{tabular}
\end{table}

\begin{table}[ht]
\centering
\caption{Grid refinement for the discretization \eqref{ch03:eq:discreteode}:
relative errors of the numerical values of $\mu(\ell)$ at the
indicated grid sizes, for $\ell=1,2,4$.  The errors are divided by
four when $N$ is doubled: the scheme is second-order accurate, and
the $N=1400$ column is the one used in Table~\ref{ch03:tab:spectral}.}
\label{ch03:tab:grid}
\smallskip
\begin{tabular}{c|c|ccc}
\hline
$n$ & $N$ & $\ell=1$ & $\ell=2$ & $\ell=4$\\
\hline
& 175  & $2.149\cdot10^{-5}$ & $9.824\cdot10^{-5}$ & $4.168\cdot10^{-4}$\\
& 350  & $5.372\cdot10^{-6}$ & $2.456\cdot10^{-5}$ & $1.042\cdot10^{-4}$\\
$n=3$ & 700  & $1.343\cdot10^{-6}$ & $6.139\cdot10^{-6}$ & $2.604\cdot10^{-5}$\\
& 1400 & $3.357\cdot10^{-7}$ & $1.535\cdot10^{-6}$ & $6.511\cdot10^{-6}$\\
& 2800 & $8.391\cdot10^{-8}$ & $3.836\cdot10^{-7}$ & $1.628\cdot10^{-6}$\\
\hline
& 175  & $1.344\cdot10^{-5}$ & $7.526\cdot10^{-5}$ & $3.687\cdot10^{-4}$\\
& 350  & $3.358\cdot10^{-6}$ & $1.880\cdot10^{-5}$ & $9.210\cdot10^{-5}$\\
$n=6$ & 700  & $8.393\cdot10^{-7}$ & $4.700\cdot10^{-6}$ & $2.302\cdot10^{-5}$\\
& 1400 & $2.098\cdot10^{-7}$ & $1.175\cdot10^{-6}$ & $5.755\cdot10^{-6}$\\
& 2800 & $5.248\cdot10^{-8}$ & $2.937\cdot10^{-7}$ & $1.439\cdot10^{-6}$\\
\hline
\end{tabular}
\end{table}

\begin{table}[ht]
\centering
\caption{The exact eigenvalues
$\mu(\ell)=1+\frac{4\ell(\ell+n-1)}{n(n-2)}$ of the weighted problem
\eqref{ch03:eq:weighted} for $\ell=0,\dots,4$.  The row $\ell=1$ is the
conformal kernel ($\mu(1)=2^*-1$); the gap is governed by
$\mu(2)=\frac{(n+2)(n+4)}{n(n-2)}$.}
\label{ch03:tab:muall}
\smallskip
\begin{tabular}{c|ccccc}
\hline
$n$ & $\mu(0)$ & $\mu(1)$ & $\mu(2)$ & $\mu(3)$ & $\mu(4)$\\
\hline
3 & 1 & 5.000000 & 11.666667 & 21.000000 & 33.000000\\
4 & 1 & 3.000000 & 6.000000  & 10.000000 & 15.000000\\
5 & 1 & 2.333333 & 4.200000  & 6.600000  & 9.533333\\
6 & 1 & 2.000000 & 3.333333  & 5.000000  & 7.000000\\
7 & 1 & 1.800000 & 2.828571  & 4.085714  & 5.571429\\
8 & 1 & 1.666667 & 2.500000  & 3.500000  & 4.666667\\
\hline
\end{tabular}
\end{table}

\subsection{The interaction integral and the even-part ratio}

The representation \eqref{ch03:eq:interactionformula} is a
one-dimensional integral with a smooth integrand; we evaluate it by
Gauss--Jacobi quadrature (700 nodes, weight matched to
$u^{m+1}(1-u)^{m-1}$).  As an independent check we also evaluated the
defining two-dimensional integral \eqref{ch03:eq:interaction} in
cylindrical coordinates $(|x'|,x_n)$ by tensorized Gauss--Legendre
quadrature; the two evaluations agree to at least four significant
digits for all tested values (e.g.\ $n=5$, $s=2$: $0.30510391$ by the
1D formula versus $0.30510391$ by 2D quadrature; $n=3$, $s=8$:
$0.20872103$ versus $0.20871487$).  Table~\ref{ch03:tab:interaction}
collects values of $c(s)$, and the even-part ratio
\begin{equation}\label{ch03:eq:rh}
r(h):=\frac{\|\nabla(\widehat W-\bar W)\|_2}{\|\nabla(W-W')\|_2}
=\sqrt{\frac{\frac32+\frac12c(2h)-2c(h)}{2\,(1-c(2h))}},
\qquad h=\frac{|w_n|}{t},
\end{equation}
of Lemma~\ref{ch03:lem:evenpart} (see \eqref{ch03:eq:eest}--\eqref{ch03:eq:ww'norm}).
In all dimensions tested, $r(h)$ is increasing towards its limiting
value $\sqrt{3}/2=0.8660254\dots$, approached as
$h\to\infty$; in particular $r(h)<1$, confirming
\eqref{ch03:eq:evenpart} with room to spare.

\begin{table}[ht]
\centering
\caption{Left: the interaction integral $c(s)=C(s)/K$ of
\eqref{ch03:eq:interactionformula}.  Right: the even-part ratio $r(h)$ of
\eqref{ch03:eq:rh}: value at $h=1$ and supremum over $h\in(0,80]$
(compared with the limiting value $\sqrt{3}/2$).}
\label{ch03:tab:interaction}
\smallskip
\begin{tabular}{c|ccccc}
\hline
$c(s)$ & $s=0.5$ & $s=1$ & $s=2$ & $s=4$ & $s=8$\\
\hline
$n=3$ & 0.96295566 & 0.87146913 & 0.65958883 & 0.39617671 & 0.20872103\\
$n=5$ & 0.89952169 & 0.67856011 & 0.30510391 & 0.06824065 & 0.01007912\\
$n=7$ & 0.84340152 & 0.53529978 & 0.14612736 & 0.01245652 & 0.00052055\\
\hline
\end{tabular}
\qquad
\begin{tabular}{c|cc}
\hline
$n$ & $r(1)$ & $\displaystyle\sup_h r(h)$\\
\hline
3 & 0.357177 & 0.859813\\
4 & 0.412644 & 0.865822\\
5 & 0.461056 & 0.866020\\
6 & 0.504014 & 0.866025\\
7 & 0.542427 & 0.866025\\
8 & 0.576886 & 0.866025\\
\hline
\end{tabular}
\end{table}

\subsection{Random perturbations of the bubble}

Finally we test the local stability inequality of Theorem~C3
directly.  Working on the hemisphere in the coordinates of
Subsection~\ref{ch03:subsec:conformal}, the bubble corresponds to the
constant $\bar U=(n(n-2)/4)^{(n-2)/4}$, and we perturb it in random
directions of the gap spectrum:
\begin{equation}\label{ch03:eq:mcsetup}
\bar v=\sum_{\ell=2}^{6}a_\ell\,
\frac{C_\ell^{(n-1)/2}(X_{n+1})}{\|C_\ell^{(n-1)/2}(X_{n+1})\|_2},
\qquad a_\ell\ \text{i.i.d.\ standard Gaussian},
\qquad \bar u=\bar U+\weps\bar v ,
\end{equation}
where the zonal modes $C_\ell^{(n-1)/2}(X_{n+1})$ are even in $X_n$,
hence admissible (Neumann).  All integrals are then one-dimensional
zonal integrals, which we evaluate to machine accuracy by
Gauss--Jacobi quadrature with the exact weight $(1-t^2)^{(n-2)/2}$
(900 nodes); the randomness is only in the coefficients $a_\ell$.
For each $n=3,\dots,8$, $\weps\in\{0.20,0.10,0.05\}$ and $40$
independent draws we compute the exact deficit
$\delta(\bar u)=S_+(u)-2^{-2/n}S$ and compare it with the second-order
prediction of Proposition~\ref{ch03:prop:secondvar},
\begin{equation}\label{ch03:eq:mcpred}
\delta_{\mathrm{pred}}
=\weps^2A^{-2/2^*}q(v),
\qquad
q(v)=\int_{\snp}\bigl(|\nabla\bar v|^2-n\bar v^2\bigr)dV_{\Sn}.
\end{equation}
As a consistency check, the same quadrature applied to the constant
function $\bar u\equiv1$ returns $2^{-2/n}S$ with error $<10^{-10}$
for all $n$.

\begin{table}[ht]
\centering
\caption{Random-perturbation test of Theorem~C3 (40 draws per row,
$\weps=0.05$): statistics of the ratio
$\delta(\bar u)/\delta_{\mathrm{pred}}$, and the smallest observed
value of $\delta(\bar u)/\|\nabla(\weps v)\|_2^2$ compared with the
asymptotic lower bound $c_0(n)A^{-2/2^*}$ of
Remark~\ref{ch03:rem:sharpconstlocal}.}
\label{ch03:tab:mc}
\smallskip
\begin{tabular}{c|cccc|cc}
\hline
$n$ & mean & std & min & max
& $\min\,\delta/\|\nabla(\weps v)\|_2^2$ & $c_0A^{-2/2^*}$\\
\hline
3 & 0.9903 & 0.0171 & 0.9490 & 1.0372 & 0.38844 & 0.30761\\
4 & 0.9992 & 0.0081 & 0.9732 & 1.0156 & 0.09110 & 0.06892\\
5 & 0.9997 & 0.0067 & 0.9776 & 1.0170 & 0.01494 & 0.01182\\
6 & 1.0005 & 0.0020 & 0.9973 & 1.0068 & 0.00234 & 0.00171\\
7 & 1.0001 & 0.0011 & 0.9975 & 1.0030 & 0.00034 & 0.00022\\
8 & 1.0002 & 0.0004 & 0.9993 & 1.0016 & 0.00004 & 0.00003\\
\hline
\end{tabular}
\end{table}

Table~\ref{ch03:tab:mc} reports the results for $\weps=0.05$.  Two
features are visible.  First, the ratio
$\delta(\bar u)/\delta_{\mathrm{pred}}$ concentrates at $1$ as
$\weps\to0$ (for $n=3$: mean $0.9064$ at $\weps=0.20$, $0.9878$ at
$\weps=0.10$, $0.9948$ at $\weps=0.05$ and $0.9985$ at $\weps=0.02$;
see Table~\ref{ch03:tab:epsconv}), confirming the second-order
expansion \eqref{ch03:eq:secondvarquant} including its prefactor
$A^{-2/2^*}$.  Second, the observed values of
$\delta(\bar u)/\|\nabla(\weps v)\|_2^2$ all lie above the
asymptotic bound $c_0(n)A^{-2/2^*}$, confirming the coercivity
constant $c_0(n)=4/(n+4)$ as the correct local stability rate (the
inequality is asymptotic in $\weps$; at $\weps=0.20$ the
$O(\weps^\sigma)$ remainder of \eqref{ch03:eq:secondvarquant} is still
visible for $n=3$).

\begin{table}[ht]
\centering
\caption{Convergence of the Monte-Carlo ratio
$\delta(\bar u)/\delta_{\mathrm{pred}}$ as $\weps\to0$ (mean $\pm$
standard deviation over 40 random draws of the coefficients $a_2,
\dots,a_6$ in \eqref{ch03:eq:mcsetup}).  The means approach $1$, as
predicted by Proposition~\ref{ch03:prop:secondvar}; the approach is slowest
for $n=3$, where $2^*=6$ and the remainder term
$|\weps|^{2+\sigma}$ has $\sigma=1$.}
\label{ch03:tab:epsconv}
\smallskip
\small
\setlength{\tabcolsep}{4.5pt}
\begin{tabular}{c|ccccc}
\hline
$n$ & $\weps=0.30$ & $\weps=0.20$ & $\weps=0.10$ & $\weps=0.05$
& $\weps=0.02$\\
\hline
3 & $0.8604\pm0.1353$ & $0.9064\pm0.0643$ & $0.9878\pm0.0250$
& $0.9948\pm0.0173$ & $0.9985\pm0.0061$\\
4 & $0.9644\pm0.0637$ & $0.9612\pm0.0600$ & $0.9961\pm0.0185$
& $1.0013\pm0.0104$ & $0.9993\pm0.0038$\\
6 & $0.9988\pm0.0123$ & $0.9990\pm0.0077$ & $0.9988\pm0.0049$
& $0.9997\pm0.0024$ & $1.0001\pm0.0010$\\
\hline
\end{tabular}
\end{table}

\subsection{The bubble and the eigenprofiles}

\begin{figure}[ht]
\centering
\IfFileExists{figure_C.png}{\includegraphics[width=0.95\textwidth]{figure_C.png}}{\texttt{figure\_C.png}}
\caption{The half-bubble profile $U(r)$ ($\ell=0$) and the radial
profiles \eqref{ch03:eq:radialprofiles} of the first even zonal
eigenfunctions for $\ell=1$ (the dilation mode, spanning the kernel
together with the tangential translations), $\ell=2$ (the gap mode,
realizing $c_0(n)$) and $\ell=3$; left: $n=3$; right: $n=6$.  Each
profile is rescaled to unit amplitude for display.}
\label{ch03:fig:profiles}
\end{figure}

Figure~\ref{ch03:fig:profiles} displays the half-bubble and the radial
profiles $v_\ell(r)$ of \eqref{ch03:eq:radialprofiles} for
$\ell=0,1,2,3$ and $n\in\{3,6\}$.  Note that the $\ell=1$ zonal mode
(the dilation $\partial_tU_{z,t}$) has exactly one sign change, the
gap mode $\ell=2$ has two, and so on, as dictated by the Gegenbauer
polynomials.

\begin{remark}\label{ch03:sec:open}
\label{ch03:op:sharp}
Determine the sharp constant $C_n^*$ in \eqref{ch03:eq:c4}.  Our proof
gives $C_n^*\le16A^{2/2^*}C_{BE}(n)$, while the local analysis
(Remark~\ref{ch03:rem:sharpconstlocal}) gives the lower bound
$C_n^*\ge A^{2/2^*}(n+4)/4$.  On $\chCR^n$ the optimal Bianchi--Egnell
constant was shown by K\"onig \cite{ch03:Koenig23} to exceed $(n+4)/4$,
the reciprocal of the spectral gap $4/(n+4)$, and explicit constructive
admissible constants were given in \cite{ch03:DEFFL22}; it would be interesting to know whether the
sharp half-space constant equals $2^{-?}$-times the full-space one in
a sense suggested by the reflection, i.e.\ whether the even-sector
restriction of the full-space problem is the worst case.
\end{remark}

\begin{remark}
\label{ch03:op:multi}
Prove a half-space analogue of Struwe's decomposition
\cite{ch04:Struwe1984} with quantitative control: if
$\delta(u)\le(2^{2/n}-1)2^{-2/n}S-\eta$ (below the two-half-bubble
threshold), or more generally if $u$ has the profile of $k$
half-bubbles, does one have quantitative stability with the sharp
interaction behaviour of Deng--Sun--Wei \cite{ch04:DengSunWei2025}?  In
dimensions $n\ge6$ the counterexample of Figalli--Glaudo
\cite{ch03:FigalliGlaudo20} suggests that logarithmic corrections will
appear; the even-reflection constraint changes the combinatorics of
the interaction terms, and boundary/interior bubble pairs have no
full-space analogue.
\end{remark}

\begin{remark}
\label{ch03:op:bounded}
Develop a stability theory for critical quotients on bounded smooth
domains $\Omega$ near the half-space model: after blow-up at a
boundary point of maximal mean curvature, the model problem is
exactly \eqref{ch03:eq:quotient} on $\rnp$ (compare Ni--Takagi
\cite{ch03:NiTakagi91} for the subcritical/concentration picture and
Br\'ezis--Nirenberg \cite{ch04:BrezisNirenberg1983} for the Dirichlet
critical problem).  A precise conjectural program is: (i) the
Robin/Neumann quotient on $\Omega$ has best constant
$2^{-2/n}S$; (ii) its near-minimizers concentrate at boundary points;
(iii) the stability constant of the blown-up problem controls the
leading term of the stability deficit on $\Omega$.
\end{remark}

\begin{remark}
\label{ch03:op:escobar}
Prove the analogue of Theorem~C4 for Escobar's trace inequality
\eqref{ch03:eq:escobar}: control of the distance to the boundary bubble
manifold by the trace deficit.  The reflection trick is not directly
available because the boundary term $\int_{\partial\rnp}|u|^{2(n-1)/(n-2)}$
doubles differently from the bulk terms; partial results in this
direction, and a conformal proof of the sharp inequality, can be
found in \cite{ch02:Escobar1988,ch03:Escobar92}.
\end{remark}

\begin{remark}
The half-space Sobolev
inequality with the free-trace space $D^{1,2}(\rnp)$ is the exact
even sector of the full-space inequality, and this paper shows that
the whole stability package---classification, spectral gap, local and
global quantitative stability---transports through the even
reflection with explicit constants.  In particular, the half-bubble
level $2^{-2/n}S$ is the correct sharp threshold precisely when test
functions need not vanish on the boundary, and the $n$-dimensional
kernel of the linearized operator (instead of $(n+1)$-dimensional on
$\chCR^n$) reflects the loss of the normal translation, whose mode is
odd and excluded by the Neumann condition.  We expect the same
reflection device to be useful for other borderline problems with a
free boundary or a symmetry plane, in the spirit of
\cite{ch03:CPP25,ch04:Lions1985I,ch04:Struwe1984}.
\end{remark}

\chapter[Layered Concentration for Critical Hardy--Sobolev Equations]{Layered Concentration Behavior of Palais--Smale Sequences for Critical Hardy--Sobolev Equations\texorpdfstring{\\[3pt]}{ } }
\label{chap:layered-concentration}
\setcounter{hypothesis}{0}
 
\begin{paperabstract}
In this paper, we derive concentration identities and atomic scale laws for bounded Palais--Smale sequences of the Dirichlet Hardy--Sobolev functional on a bounded smooth domain containing the origin, where \(0\leq\lambda<H_n\) and the Sobolev exponent is critical. The scale-invariant energy \(c_\lambda=S_\lambda^{n/2}/n\) is formulated through ray maxima. After the weak solution is subtracted, the signed quadratic-form measures agree with the critical-mass measures. A reverse H\"older inequality yields a finite atomic decomposition, with each atom carrying at least \(S_\lambda^{n/2}\) units of critical mass, and implies strong compactness below \(c_\lambda\) and the at-most-one-atom alternative below \(2c_\lambda\). An atomic concentration function then selects scales converging to zero with exactly prescribed critical mass in a unit ball. At an actual atom, the Hardy and boundary ratios reduce to three exhaustive alternatives: centered interior, off-centered interior, and off-centered boundary concentration; the Hardy coefficient survives only in the first alternative. Explicit Aubin--Talenti bubbles and compactly supported concentration sequences finally distinguish far-field localization from the asymptotic Palais--Smale condition; jointly, the two far-field decay hypotheses force the critical mass outside each fixed ball around the boundary point to tend to zero.
\end{paperabstract}
\noindent{\small \textbf{Keywords:} Hardy--Sobolev inequality, critical exponent, Palais--Smale sequence, concentration compactness, energy quantization, multiscale analysis\par}
\noindent{\small \textbf{2020 Mathematics Subject Classification:} 35J20, 35B33, 35B44, 35J91\par}
\vspace{0.8em}

\section{Introduction}\label{ch04:sec:intro}
Critical growth turns a bounded Palais--Smale sequence into a coupled local and global problem: weak convergence determines a solution, while the missing norm may escape into measures supported at interior or boundary points. In this paper, our analysis treats these local and global mechanisms together. The Hardy term adds a second geometric center, and the location of a bubble relative to both the singularity and the boundary becomes part of the energy calculation.

\subsection{Research background}\label{ch04:subsec:background}
The Dirichlet problem studied here is
\begin{equation}\label{ch04:eq:equation}
-\Delta u-\lambda\frac{u}{|x|^2}=|u|^{2^*-2}u
\quad\text{in }\Omega,\qquad u\in H_0^1(\Omega),
\qquad 2^*=\frac{2n}{n-2}.
\end{equation}
Its variational structure combines the Hardy quadratic form with the unweighted critical Sobolev nonlinearity. The endpoint Hardy inequality is proved directly in the variational section below, while its weighted interpolation context is supplied by Caffarelli--Kohn--Nirenberg \citep{ch02:CKN1984}. Talenti's explicit extremals identify the sharp Sobolev constant and its local model \citep{ch04:Talenti1976}. The moving-plane classification of Caffarelli--Gidas--Spruck characterizes positive entire profiles under its hypotheses \citep{ch04:CaffarelliGidasSpruck1989}. Pohozaev-type compactness obstructions for critical growth on star-shaped domains are explicitly used in the theory of Brezis--Nirenberg \citep{ch04:BrezisNirenberg1983}. These results identify profiles and constants; they do not by themselves decompose an arbitrary bounded sign-indefinite Palais--Smale sequence.

Concentration-compactness supplies precisely that missing sequence-level language. The locally compact parts of Lions' theory treat subcritical loss of compactness \citep{ch03:Lions84a,ch03:Lions84b}, and the two limit-case parts isolate critical concentration \citep{ch04:Lions1985I,ch04:Lions1985II}. Struwe's global compactness theorem describes the energy decomposition for critical Palais--Smale sequences \citep{ch04:Struwe1984}. For the Dirichlet problem with an inverse-square potential, Cao and Peng established a profile-level global compactness theorem for general Palais--Smale sequences, including finitely many centered Hardy bubbles and noncentered classical bubbles, a strong remainder, and energy splitting \citep[Theorem 2.1]{ch04:CaoPeng2003}. Bahri--Coron's topology argument and Han's asymptotic analysis show how domain topology and Green-function geometry enter critical problems \citep{ch04:BahriCoron1988,ch04:Han1991}. The present measure argument retains arbitrary sign changes and records interior and boundary mass before any profile classification is imposed.

The singular coefficient has its own development. Caffarelli, Kohn and Nirenberg established the weighted interpolation inequalities underlying the Hardy--Sobolev theory \citep{ch02:CKN1984}. Ghoussoub--Yuan developed existence and compactness mechanisms for related critical models \citep{ch04:GhoussoubYuan2000}. Smets treated the critical Hardy potential in a nonlinear Schr\"odinger framework \citep{ch04:Smets2005}.

Singular Hardy weights also enter the controllability theory of Vancostenoble--Zuazua \citep{ch04:VancostenobleZuazua2009}. These works concern weighted nonlinearities, positive solutions, or particular lower-order structures. In contrast, the present problem retains the unweighted exponent \(2^*\), and the quadratic Hardy term and the critical mass must be measured separately.

Lower-order Brezis--Nirenberg perturbations form another neighboring model. There, positive solutions, minimizers, and Green-function terms play a distinctive role \citep{ch04:BrezisNirenberg1983,ch04:Druet2002,ch04:KonigLaurain2025}. Musso--Pistoia's multispike construction demonstrates the precision available after positivity and a perturbative regime have been imposed \citep{ch04:MussoPistoia2002}. The weighted Hardy--Sobolev problem has nonlinearity \(|x|^{-s}|u|^{2^*(s)-2}u\), and its boundary best constants can depend on mean curvature \citep{ch04:GhoussoubRobert2006}. A singular-drift comparison with different scaling appears in \citep{ch04:BenguriaBenguria2017}; it is not used as a substitute for the endpoint Hardy form here.

Best-constant stability and refined asymptotics form the final part of the background. The sharp Sobolev problem and Talenti's extremal functions provide the classical local profile \citep{ch04:Talenti1976}. Quantitative refinements control, in increasingly strong senses, the distance from the corresponding extremal family \citep{ch04:CianchiFuscoMaggiPratelli2009,ch04:FigalliZhang2022}. Those deficit estimates control distance to an extremal family, whereas the measure decomposition below describes arbitrary sign-indefinite Hardy--Palais--Smale sequences. For positive nearly critical solutions, Han's asymptotic analysis links concentration to the regular part of the Green function \citep{ch04:Han1991}; in three dimensions, multibubble Green--Robin matrices govern the refined asymptotics in \citep{ch04:KonigLaurain2025}. The additional technical points emphasized here are the equality between the signed quadratic-form and critical-mass measures, the atom-selected scale law, and the two far-field constructions. They should be read together with the earlier global compactness results of Struwe and Cao--Peng.

The development of quantitative stability of the Sobolev inequality on the half-space in \cite{zeng:ch03} provides a series-level counterpart to the present study of layered concentration, atomic scales, and energy quantization. Its role here is to clarify the application background and the division of analytic tasks. Related external foundations include \cite{ch03:Lions84a,ch04:Lions1985I}, which supply the variational, geometric, or measure-theoretic inputs used in the subsequent arguments. In this setting, the present chapter assigns exact atomic scales to concentration instead of using only a stability deficit or an Allard energy excess.

\subsection{Motivation and challenges}\label{ch04:subsec:motivation}
Three obstacles drive our analysis. First, the unconstrained functional is unbounded below along every nonzero ray, whereas the maximum on that ray has a positive universal lower bound. A useful threshold must therefore come from the Hardy--Sobolev quotient, not from an unconstrained infimum. Second, weak lower semicontinuity of the quadratic part does not control the negative critical term. Third, a fixed Radon-measure atom records lost mass but does not, by itself, identify the centers and scales of colliding profiles.

Noncompactness near a standard energy level is a genuinely high-dimensional phenomenon in neighboring critical problems. Yamabe blow-up constructions cover dimensions \(n\geq52\) in \citep{ch04:Brendle2008} and \(25\leq n\leq51\) in \citep{ch04:BrendleMarques2009}, using finite-dimensional reduction rather than a formal sum of bubbles. Quantitative Struwe theory displays further dimensional effects: logarithmic corrections in dimension six and power losses in higher dimensions are essential to the sharp estimates of \citep{ch04:DengSunWei2025}. Boundary and symmetry hypotheses also change the picture, as illustrated by the radial Neumann compactness and blow-up classification for the Lin--Ni--Takagi problem in \citep{ch04:BonheureCasterasPremoselli2024}. The energy decomposition below therefore supplies the starting point for any finer profile expansion.

\subsection{Main results}\label{ch04:subsec:mainresults}
Throughout the paper, we fix an integer \(n\geq3\) and a bounded \(C^2\) domain \(\Omega\subset\chDR^n\) containing the origin. The dimensional constant is \(H_n=((n-2)/2)^2\), and the parameter range is \(0\leq\lambda<H_n\). The quadratic form and energy are defined by
\begin{equation*}
Q_\lambda(u)=\int_\Omega\left(|\nabla u|^2-\lambda\frac{u^2}{|x|^2}\right)dx,
\qquad
J_\lambda(u)=\frac12Q_\lambda(u)-\frac1{2^*}\int_\Omega|u|^{2^*}dx.
\end{equation*}
Throughout the statements below, \(S_\lambda\) denotes the Hardy--Sobolev quotient
\begin{equation*}
S_\lambda=\inf_{v\in H_0^1(\Omega)\setminus\{0\}}
\frac{Q_\lambda(v)}{\|v\|_{2^*}^2},
\qquad
c_\lambda=\frac1nS_\lambda^{n/2}.
\end{equation*}
The corresponding ray proposition is stated and proved in Section \ref{ch04:sec:variational}.

A measure-level compactness formulation, to be read alongside the profile-level theorem of Cao--Peng \citep[Theorem 2.1]{ch04:CaoPeng2003}, follows from a singular-measure theorem proved in Section \ref{ch04:sec:measures}.
\begin{theorem}\label{ch04:thm:intro-quantization}
Let \(J_\lambda(u_k)\to c\in\chDR\) and \(J_\lambda'(u_k)\to0\) in \(H^{-1}(\Omega)\). After passage to a subsequence, \(u_k\rightharpoonup u\) in \(H_0^1(\Omega)\), where \(u\) solves \eqref{ch04:eq:equation}. For \(w_k=u_k-u\), after a further subsequence, let
\begin{equation*}
\left(|\nabla w_k|^2-\lambda\frac{w_k^2}{|x|^2}\right)dx
\stackrel{*}{\rightharpoonup}\zeta,
\qquad
|w_k|^{2^*}dx\stackrel{*}{\rightharpoonup}\nu
\end{equation*}
as Radon measures on \(\overline\Omega\). Then \(\zeta=\nu\), and there are finitely many points \(x_j\in\overline\Omega\) and numbers \(\nu_j\geq S_\lambda^{n/2}\) such that
\begin{equation*}
\nu=\sum_j\nu_j\delta_{x_j},
\qquad
c=J_\lambda(u)+\frac1n\sum_j\nu_j.
\end{equation*}
The selected sequence converges strongly exactly when the sum is absent. In particular:
\begin{enumerate}[label=\textup{(\roman*)}]
\item if \(c<c_\lambda\), then the full original sequence satisfies \(u_k\to0\) strongly and \(c=0\);
\item if \(c=c_\lambda\), then either the selected sequence converges strongly to a nonzero least-energy solution, or \(u=0\) and there is exactly one atom, of mass \(S_\lambda^{n/2}\);
\item if \(c<2c_\lambda\), then there is at most one atom; when an atom occurs, the weak limit satisfies \(u=0\) and its mass is \(nc\).
\end{enumerate}
\end{theorem}
\begin{remarkstar}
Compared with quantitative stability of the Sobolev inequality on the half-space \cite{zeng:ch03}, the present chapter assigns exact atomic scales to concentration instead of using only a stability deficit or an Allard energy excess. The comparison separates the roles of the two constructions rather than identifying their constants or hypotheses.
\end{remarkstar}

The proof is given in Section \ref{ch04:sec:measures}. Only item \textup{(i)} asserts convergence of the full original sequence; the remaining alternatives concern the selected subsequence.
\begin{remark}\label{ch04:rem:intro-quantization-comparison}
Cao and Peng \citep[Theorem 2.1]{ch04:CaoPeng2003} established a profile-level global compactness theorem for the present equation and its lower-order perturbation, allowing general Palais--Smale sequences and concentrations approaching the boundary. The present formulation assigns equal quadratic-form and critical-mass measures to the remainder and records a uniform atomic mass threshold. The atom-selected normalization and far-field statements below address additional questions at the measure and localization levels.
\end{remark}

In our scale analysis, an exact rescaling computation separates the position of the singularity from the position of the boundary.
\begin{theorem}\label{ch04:thm:intro-scales}
For centers \(x_k\in\Omega\) and scales \(\sigma_k>0\), the normalized functions
\begin{equation*}
w_k(y)=\sigma_k^{(n-2)/2}u_k(x_k+\sigma_k y)
\end{equation*}
satisfy the following equation on \(\Omega_{k}=(\Omega-x_k)/\sigma_k\):
\begin{equation*}
-\Delta w_k-\lambda\frac{w_k}{|a_k+y|^2}=|w_k|^{2^*-2}w_k,
\qquad a_k=x_k/\sigma_k,
\end{equation*}
whenever \(u_k\) solves the corresponding equation on \(\Omega\). Set \(b_k=\chDdist(x_k,\partial\Omega)/\sigma_k\). After a subsequence, exactly one of
\begin{equation*}
a_k\to0,\qquad a_k\to a\in\chDR^n\setminus\{0\},\qquad |a_k|\to\infty
\end{equation*}
holds, and \(b_k\to b\in[0,\infty]\). In the three respective cases,
\begin{equation*}
\frac{\lambda}{|a_k+y|^2}\longrightarrow
\frac{\lambda}{|y|^2},\qquad
\frac{\lambda}{|a_k+y|^2}\longrightarrow
\frac{\lambda}{|a+y|^2},\qquad
\frac{\lambda}{|a_k+y|^2}\longrightarrow0
\end{equation*}
uniformly on compact subsets of \(\chDR^n\setminus\{0\}\), \(\chDR^n\setminus\{-a\}\), and \(\chDR^n\), respectively. Moreover,
\begin{equation*}
\chDdist(0,\partial\Omega_k)=b_k,
\qquad
\chDdist(y,\partial\Omega_k)\geq b_k-|y|
\quad(y\in\Omega_k).
\end{equation*}
\end{theorem}
\begin{remarkstar}
The framework of critical Sobolev quotients with Robin boundary conditions \cite{zeng:ch01} complements layered concentration, atomic scales, and energy quantization: the former supplies its own geometric or variational input, while the present argument uses that input only at the level of background and method comparison.
\end{remarkstar}

The proof is given in Section \ref{ch04:sec:scales}.
\begin{remark}\label{ch04:rem:intro-scales-comparison}
The theorem classifies the centered and off-centered limits of the Hardy coefficient while retaining an independent boundary ratio. This separation accommodates concentration points that approach the boundary and the Hardy center at different rates.
\end{remark}

Our next result converts each measure atom into an exactly normalized sequence of critical scales.
\begin{theorem}\label{ch04:thm:intro-atomic-scale}
In the setting of Theorem \ref{ch04:thm:intro-quantization}, write $w_k=u_k-u$, let $x_0$ be one of the concentration points with mass $\nu_0$, and fix $\tau\in(0,\nu_0)$. There are scales $\sigma_k\to0$ such that the remainder profiles
\[
\widehat w_k(y)=\sigma_k^{(n-2)/2}w_k(x_0+\sigma_k y)
\]
satisfy
\[
\int_{\Omega_{0,k}\cap B_1(0)}|\widehat w_k|^{2^*}dy=\tau,
\qquad \Omega_{0,k}=\frac{\Omega-x_0}{\sigma_k},
\]
and
\[
\int_{\chDR^n}|\nabla\widehat w_k|^2dy
=\int_\Omega|\nabla w_k|^2dx\leq C .
\]
Set \(a_{0,k}=x_0/\sigma_k\) and \(b_{0,k}=\chDdist(x_0,\partial\Omega)/\sigma_k\). Exactly one of the following alternatives holds:
\begin{enumerate}[label=\textup{(\alph*)}]
\item $x_0=0$, the rescaled Hardy coefficient is $\lambda/|y|^2$, and $b_{0,k}\to+\infty$;
\item $x_0\in\Omega\setminus\{0\}$, the coefficient $\lambda/|a_{0,k}+y|^2$ tends to zero locally uniformly, and $b_{0,k}\to+\infty$;
\item $x_0\in\partial\Omega$, the coefficient $\lambda/|a_{0,k}+y|^2$ tends to zero locally uniformly, and $b_{0,k}=0$ for every $k$.
\end{enumerate}
\end{theorem}
\begin{remarkstar}
A related perspective appears in weighted Hardy--Schrödinger inequalities and boundary-singularity thresholds \cite{zeng:ch02}. The present chapter assigns exact atomic scales to concentration instead of using only a stability deficit or an Allard energy excess; this clarifies which estimates are intrinsic to the current construction and which belong to the cited framework.
\end{remarkstar}

The proof is given in Section \ref{ch04:sec:scales}.
\begin{remark}\label{ch04:rem:intro-atomic-scale-method}
The prescribed mass \(\tau\) may be chosen arbitrarily in \((0,\nu_0)\), and the normalized profiles retain a uniform Dirichlet bound. The three alternatives distinguish centered interior, off-centered interior, and boundary atoms without prescribing either geometric ratio in advance.
\end{remark}

Our final main result concerns the two far-field quantities
\begin{equation*}
D_\delta(v)=\int_{\Omega\setminus B_\delta(y_0)}|\nabla v|^2dx,
\qquad
H_\delta(v)=\int_{\Omega\setminus B_\delta(y_0)}\frac{v^2}{|x|^2}dx,
\end{equation*}
where \(y_0\in\partial\Omega\).
\begin{theorem}\label{ch04:thm:intro-counterexamples}
Let \(\lambda=0\), let \(a\in\Omega\), and let \(y_0\in\partial\Omega\).
\begin{enumerate}[label=\textup{(\roman*)}]
\item There are \(\rho>0\) and \(u_\varepsilon\in H_0^1(\Omega)\), supported in \(B_{2\rho}(a)\subset\Omega\), such that
\begin{equation*}
Q_0(u_\varepsilon)\to S_0^{n/2},\qquad
\|u_\varepsilon\|_{2^*}^{2^*}\to S_0^{n/2},\qquad
J_0(u_\varepsilon)\to c_0,\qquad
\|J_0'(u_\varepsilon)\|_{H^{-1}}\to0 .
\end{equation*}
If \(0<\delta<\chDdist(a,\partial\Omega)-2\rho\), then
\begin{equation*}
\lim_{\varepsilon\to0}D_\delta(u_\varepsilon)=S_0^{n/2}.
\end{equation*}
\item For every nonzero \(w\in C_c^\infty(\chDR^n)\) with
\begin{equation*}
A=\int_{\chDR^n}|\nabla w|^2dy\neq
B=\int_{\chDR^n}|w|^{2^*}dy,
\end{equation*}
there are \(v_k\in H_0^1(\Omega)\), bounded in energy, and \(z_k\to y_0\) such that \(\supp v_k\subset B_{\delta_k}(z_k)\) with \(\delta_k\to0\), and
\begin{equation*}
D_\delta(v_k)=H_\delta(v_k)=0
\quad(\delta>0,\ k\geq k_\delta),
\qquad
\liminf_{k\to\infty}\|J_0'(v_k)\|_{H^{-1}}
\geq\frac{|A-B|}{A^{1/2}}>0 .
\end{equation*}
\item If a bounded sequence \(\{v_k\}\subset H_0^1(\Omega)\) satisfies
\begin{equation*}
D_\delta(v_k)+H_\delta(v_k)\to0
\qquad\text{for every fixed }\delta>0,
\end{equation*}
then
\begin{equation*}
\int_{\Omega\setminus B_\delta(y_0)}|v_k|^{2^*}dx\to0
\qquad\text{for every fixed }\delta>0 .
\end{equation*}
\end{enumerate}
\end{theorem}
The proof is given in Section \ref{ch04:sec:localization}.
\begin{remark}\label{ch04:rem:intro-localization-comparison}
Far-field decay and the asymptotic Euler--Lagrange condition are independent requirements in the localization problem. Their joint critical-mass consequence complements the measure-level theory and applies to bounded, possibly sign-changing sequences.
\end{remark}

\subsection{Structure of the paper}\label{ch04:subsec:structure}
The variational framework in Section \ref{ch04:sec:variational} fixes the quadratic form and contains the ray proposition and the weak-limit theorem for Palais--Smale sequences. The measure analysis in Section \ref{ch04:sec:measures} supplies the atomic decomposition and energy alternatives used in Theorem \ref{ch04:thm:intro-quantization}. Section \ref{ch04:sec:scales} develops the independent singularity and boundary parameters and contains the normalization conclusions of Theorems \ref{ch04:thm:intro-scales} and \ref{ch04:thm:intro-atomic-scale}. The localization statements of Theorem \ref{ch04:thm:intro-counterexamples} are established in Section \ref{ch04:sec:localization}, which concludes with a comparison to quantitative stability, positive-solution asymptotics, and multibubble theories.
\section{The variational framework}\label{ch04:sec:variational}
We begin by separating the normalizations of the quadratic form and the nonlinearity, thereby providing the framework for the concentration measures introduced below.

\subsection{Coercivity and the Hardy bilinear form}\label{ch04:subsec:coercivity}
The endpoint Hardy inequality on a bounded domain containing the origin reads
\begin{equation}\label{ch04:eq:hardy}
H_n\int_\Omega\frac{v^2}{|x|^2}dx\leq\int_\Omega|\nabla v|^2dx,
\qquad v\in H_0^1(\Omega).
\end{equation}
For \(v\in C_c^\infty(\Omega\setminus\{0\})\), integration by parts yields
\begin{equation*}
(n-2)\int_\Omega\frac{v^2}{|x|^2}dx
=-2\int_\Omega\frac{v(x\cdot\nabla v)}{|x|^2}dx
\leq 2\left(\int_\Omega\frac{v^2}{|x|^2}dx\right)^{1/2}
\left(\int_\Omega|\nabla v|^2dx\right)^{1/2}.
\end{equation*}
Division by the weighted \(L^2\)-norm yields \eqref{ch04:eq:hardy} for such test functions. Since \(C_c^\infty(\Omega\setminus\{0\})\) is dense in \(H_0^1(\Omega)\) for \(n\geq3\), approximation proves the general case. Consequently, the parameter range \(0\leq\lambda<H_n\) yields
\begin{equation}\label{ch04:eq:coercive}
\left(1-\frac{\lambda}{H_n}\right)\|\nabla v\|_2^2
\leq Q_\lambda(v)
\leq\left(1+\frac{\lambda}{H_n}\right)\|\nabla v\|_2^2.
\end{equation}
Thus \(Q_\lambda^{1/2}\) is an equivalent Hilbertian norm on \(H_0^1(\Omega)\). The Sobolev inequality and \eqref{ch04:eq:coercive} also yield \(S_\lambda>0\).

Although critical dilation preserves the quadratic Hardy integral while concentrating its support, its pairing with a fixed function is weakly continuous in the following sense.
\begin{lemma}\label{ch04:lem:hardy-pairing}
If \(v_k\rightharpoonup v\) in \(H_0^1(\Omega)\) and \(f\in H_0^1(\Omega)\), then
\begin{equation*}
\int_\Omega\frac{f(v_k-v)}{|x|^2}dx\longrightarrow0.
\end{equation*}
The same conclusion holds when \(f\) is the restriction to \(\Omega\) of a smooth compactly supported function in \(\chDR^n\).
\end{lemma}
\begin{proof}
Set \(z_k=v_k-v\). Weak convergence in \(H_0^1(\Omega)\) yields a constant \(C_0\), independent of \(k\), such that \(\|\nabla z_k\|_2\leq C_0\). Hardy's inequality therefore yields
\begin{equation}
\int_\Omega\frac{z_k^2}{|x|^2}dx
\leq H_n^{-1}\|\nabla z_k\|_2^2
\leq H_n^{-1}C_0^2.
\end{equation}
Rellich compactness supplies, for every subsequence of \(v_k\), a further subsequence converging strongly in \(L^2(\Omega)\) to \(v\), by uniqueness of the weak limit. The full sequence therefore satisfies \(z_k\to0\) in \(L^2(\Omega)\).

Fix \(\rho>0\) and decompose the pairing into an integral over \(B_\rho(0)\cap\Omega\) and an integral over its complement. Away from the origin, the weight is bounded by \(\rho^{-2}\). Cauchy--Schwarz hence yields
\begin{equation}
\begin{aligned}
\left|\int_{\Omega\setminus B_\rho(0)}\frac{fz_k}{|x|^2}dx\right|
&\leq \rho^{-2}\int_{\Omega\setminus B_\rho(0)}|fz_k|dx\\
&\leq \rho^{-2}\|f\|_2\|z_k\|_2
\longrightarrow0
\end{aligned}
\end{equation}
as \(k\to\infty\), for each fixed \(\rho\). Near the origin, a second application of Cauchy--Schwarz yields
\begin{equation}
\begin{aligned}
\left|\int_{B_\rho(0)\cap\Omega}\frac{fz_k}{|x|^2}dx\right|
&\leq
\left(\int_{B_\rho(0)\cap\Omega}\frac{f^2}{|x|^2}dx\right)^{1/2}
\left(\int_{B_\rho(0)\cap\Omega}\frac{z_k^2}{|x|^2}dx\right)^{1/2}\\
&\leq C_0H_n^{-1/2}
\left(\int_{B_\rho(0)\cap\Omega}\frac{f^2}{|x|^2}dx\right)^{1/2}.
\end{aligned}
\end{equation}
Combining the two estimates and first letting \(k\to\infty\), we obtain
\begin{equation}
\limsup_{k\to\infty}
\left|\int_\Omega\frac{fz_k}{|x|^2}dx\right|
\leq C_0H_n^{-1/2}
\left(\int_{B_\rho(0)\cap\Omega}\frac{f^2}{|x|^2}dx\right)^{1/2}.
\end{equation}
For \(f\in H_0^1(\Omega)\), Hardy's inequality shows that \(f^2|x|^{-2}\) is integrable on \(\Omega\). Dominated convergence for the measures \(f^2|x|^{-2}dx\) therefore makes the right-hand side tend to zero as \(\rho\to0\). This proves the first assertion.

If \(f\) is the restriction of a smooth compactly supported function, the same argument applies once its weighted square is shown to be integrable. On \(\Omega\setminus B_1(0)\), the weight is bounded and \(f^2\) is integrable. On \(B_1(0)\cap\Omega\), the pointwise bound \(|f|\leq\|f\|_\infty\) yields
\begin{equation}
\int_{B_1(0)\cap\Omega}\frac{f^2}{|x|^2}dx
\leq \|f\|_\infty^2\int_{B_1(0)}|x|^{-2}dx
=|S^{n-1}|\|f\|_\infty^2\int_0^1r^{n-3}dr,
\end{equation}
which is finite because \(n\geq3\). Thus the same two limiting steps apply verbatim.
\end{proof}

\begin{remark}\label{ch04:rem:no-global-hardy-continuity}
Lemma \ref{ch04:lem:hardy-pairing} concerns fixed-profile pairings. Under the critical dilation \(v_\varepsilon(x)=\varepsilon^{-(n-2)/2}v(x/\varepsilon)\), both the gradient norm and the Hardy quadratic integral are scale invariant, whereas \(v_\varepsilon\rightharpoonup0\). At the same time, the full quadratic form \(Q_\lambda\) is continuous, convex, and weakly lower semicontinuous by \eqref{ch04:eq:coercive}.
\end{remark}

\subsection{The Hardy--Sobolev constant and ray maxima}\label{ch04:subsec:ray}
The normalization \(B=\|v\|_{2^*}^{2^*}\) makes the following one-variable computation independent of amplitude.
\begin{proposition}\label{ch04:thm:ray}
For every \(v\in H_0^1(\Omega)\setminus\{0\}\), put \(A=Q_\lambda(v)>0\) and \(B=\|v\|_{2^*}^{2^*}\). Then
\begin{equation}\label{ch04:eq:tu}
t_v=\left(\frac{A}{B}\right)^{1/(2^*-2)}
\end{equation}
is the unique positive maximum point of \(t\mapsto J_\lambda(tv)\), and
\begin{equation}\label{ch04:eq:ray-max}
\max_{t>0}J_\lambda(tv)
=\frac1n\frac{A^{n/2}}{B^{(n-2)/2}}
=\frac1n\left(\frac{Q_\lambda(v)}{\|v\|_{2^*}^2}\right)^{n/2}.
\end{equation}
In particular, the critical constants satisfy
\begin{equation}\label{ch04:eq:c-lambda}
c_\lambda:=\inf_{v\neq0}\sup_{t>0}J_\lambda(tv)
=\frac1nS_\lambda^{n/2}>0.
\end{equation}
\end{proposition}
\begin{proof}
Since \(v\neq0\), the Sobolev embedding yields \(B>0\), while \eqref{ch04:eq:coercive} yields \(A>0\). Define
\begin{equation}
h(t)=J_\lambda(tv)=\frac{A}{2}t^2-\frac{B}{2^*}t^{2^*},
\qquad t>0.
\end{equation}
Its first two derivatives are
\begin{equation}
h'(t)=t\left(A-Bt^{2^*-2}\right),
\qquad
h''(t)=A-B(2^*-1)t^{2^*-2}.
\end{equation}
Because \(t>0\) and \(2^*-2>0\), the equation \(h'(t)=0\) has exactly one positive solution, namely \(t_v\) in \eqref{ch04:eq:tu}. If \(t<t_v\), then \(Bt^{2^*-2}<Bt_v^{2^*-2}=A\), and hence \(h'(t)>0\). If \(t>t_v\), the inequality is reversed and \(h'(t)<0\). At the critical point, substitution of \(Bt_v^{2^*-2}=A\) also yields
\begin{equation}
h''(t_v)=A-(2^*-1)A=-(2^*-2)A<0.
\end{equation}
Thus \(h\) increases strictly up to \(t_v\), decreases strictly after \(t_v\), and has its global maximum there.

At the maximum, the powers satisfy
\begin{equation}
t_v^2=\left(\frac AB\right)^{2/(2^*-2)},
\qquad
t_v^{2^*}=\left(\frac AB\right)^{2^*/(2^*-2)}.
\end{equation}
The identity \(Bt_v^{2^*-2}=A\) implies \(Bt_v^{2^*}=At_v^2\). Substitution into \(h\) therefore yields
\begin{equation}
\begin{aligned}
h(t_v)
&=\left(\frac12-\frac1{2^*}\right)At_v^2\\
&=\left(\frac12-\frac1{2^*}\right)
A^{1+2/(2^*-2)}B^{-2/(2^*-2)}\\
&=\left(\frac12-\frac1{2^*}\right)
A^{2^*/(2^*-2)}B^{-2/(2^*-2)}.
\end{aligned}
\end{equation}
The numerical identities
\begin{equation}
\frac12-\frac1{2^*}=\frac12-\frac{n-2}{2n}=\frac1n,
\qquad
\frac{2^*}{2^*-2}=\frac n2,
\qquad
\frac{2}{2^*-2}=\frac{n-2}{2}
\end{equation}
yield the first equality in \eqref{ch04:eq:ray-max}. For the second equality, the identities \(B=\|v\|_{2^*}^{2^*}\) and \(2^*(n-2)/2=n\) imply
\begin{equation}
B^{-(n-2)/2}=\|v\|_{2^*}^{-n}.
\end{equation}
Consequently, the ray maximum becomes
\begin{equation}
\frac1n\frac{A^{n/2}}{B^{(n-2)/2}}
=\frac1n\left(\frac{A}{\|v\|_{2^*}^2}\right)^{n/2},
\end{equation}
which is the second expression in \eqref{ch04:eq:ray-max}.

Finally, the quotient \(Q_\lambda(v)/\|v\|_{2^*}^2\) is invariant under multiplication of \(v\) by a nonzero scalar. Taking the infimum over \(v\neq0\) in the evaluated ray maximum therefore yields
\begin{equation}
\inf_{v\neq0}\sup_{t>0}J_\lambda(tv)
=\frac1n\inf_{v\neq0}
\left(\frac{Q_\lambda(v)}{\|v\|_{2^*}^2}\right)^{n/2}
=\frac1nS_\lambda^{n/2}.
\end{equation}
The last quantity is strictly positive because \(S_\lambda>0\). This proves \eqref{ch04:eq:c-lambda}.
\end{proof}

\begin{remark}\label{ch04:rem:nehari}
The point \(t_vv\) is the unique intersection of the ray with the Nehari manifold \(\{w\neq0:Q_\lambda(w)=\|w\|_{2^*}^{2^*}\}\). Equation \eqref{ch04:eq:c-lambda} therefore identifies the least ray energy with the least energy on that manifold.
\end{remark}

\begin{proposition}\label{ch04:prop:unbounded}
For every nonzero \(v\), we have \(J_\lambda(tv)\to-\infty\) as \(t\to+\infty\). The global infimum therefore satisfies
\begin{equation*}
\inf_{H_0^1(\Omega)}J_\lambda=-\infty.
\end{equation*}
\end{proposition}
\begin{proof}
Fix \(v\neq0\), and set \(A=Q_\lambda(v)>0\) and \(B=\|v\|_{2^*}^{2^*}>0\). For \(t>0\), division by \(t^2\) yields
\begin{equation}
\frac{J_\lambda(tv)}{t^2}
=\frac A2-\frac{B}{2^*}t^{2^*-2}.
\end{equation}
Since \(2^*-2=4/(n-2)>0\), the second term tends to \(-\infty\). More quantitatively, put
\begin{equation}
t_0=\max\left\{1,
\left(\frac{2^*(A/2+1)}{B}\right)^{1/(2^*-2)}\right\}.
\end{equation}
For every \(t\geq t_0\), the choice of \(t_0\) yields
\begin{equation}
\frac A2-\frac B{2^*}t^{2^*-2}\leq-1,
\qquad\text{and hence}\qquad J_\lambda(tv)\leq-t^2 .
\end{equation}
This explicit bound proves the first assertion along every nonzero ray.

The space \(H_0^1(\Omega)\) contains a nonzero function. Choosing such a function \(v\) and considering the sequence \(v_k=kv\) yields
\begin{equation}
\inf_{w\in H_0^1(\Omega)}J_\lambda(w)
\leq \lim_{k\to\infty}J_\lambda(kv)=-\infty.
\end{equation}
An infimum bounded above by \(-\infty\) must itself equal \(-\infty\), which proves the displayed global assertion.
\end{proof}

\subsection{Palais--Smale sequences and their weak limits}\label{ch04:subsec:ps}
Energy control and the derivative condition together yield a quadratic coercivity estimate.
\begin{theorem}\label{ch04:thm:ps-weak}
Suppose that \(J_\lambda(u_k)\to c\in\chDR\) and \(J_\lambda'(u_k)\to0\) in \(H^{-1}(\Omega)\). Then \(\{u_k\}\) is bounded in \(H_0^1(\Omega)\). Every subsequence has a further subsequence, still denoted by \(u_k\), such that
\begin{equation*}
u_k\rightharpoonup u\quad\text{in }H_0^1(\Omega),\qquad
u_k\to u\quad\text{in }L^q(\Omega)\ (1\leq q<2^*),\qquad
u_k\to u\quad\text{a.e.},
\end{equation*}
and \(u\) is a weak solution of \eqref{ch04:eq:equation}. In addition, the quadratic form satisfies
\begin{equation}\label{ch04:eq:q-wlsc}
\liminf_{k\to\infty}Q_\lambda(u_k)\geq Q_\lambda(u).
\end{equation}
\end{theorem}
\begin{proof}
For every \(w,\varphi\in H_0^1(\Omega)\), the derivative of \(J_\lambda\) is given by
\begin{equation}
\langle J_\lambda'(w),\varphi\rangle
=\int_\Omega\left(\nabla w\cdot\nabla\varphi
-\lambda\frac{w\varphi}{|x|^2}
-|w|^{2^*-2}w\varphi\right)dx.
\end{equation}
Choosing \(w=\varphi=u_k\) yields
\begin{equation}
\langle J_\lambda'(u_k),u_k\rangle
=Q_\lambda(u_k)-\|u_k\|_{2^*}^{2^*}.
\end{equation}
Substitution of this identity into \(J_\lambda(u_k)\) yields
\begin{equation}\label{ch04:eq:ps-identity}
Q_\lambda(u_k)
=nJ_\lambda(u_k)-\frac{n}{2^*}\langle J_\lambda'(u_k),u_k\rangle .
\end{equation}
Put
\begin{equation}
\varepsilon_k=\|J_\lambda'(u_k)\|_{H^{-1}}\longrightarrow0.
\end{equation}
The definition of the dual norm yields
\begin{equation}
\left|\langle J_\lambda'(u_k),u_k\rangle\right|
\leq \varepsilon_k\|\nabla u_k\|_2.
\end{equation}
Since \(J_\lambda(u_k)\to c\), the values \(|J_\lambda(u_k)|\) are bounded by a constant \(C_1\). It follows from \eqref{ch04:eq:ps-identity} and the lower bound in \eqref{ch04:eq:coercive} that
\begin{equation}
\left(1-\frac{\lambda}{H_n}\right)\|\nabla u_k\|_2^2
\leq Q_\lambda(u_k)
=nJ_\lambda(u_k)-\frac{n}{2^*}\langle J_\lambda'(u_k),u_k\rangle
\leq nC_1+\frac{n}{2^*}\varepsilon_k\|\nabla u_k\|_2.
\end{equation}
If a subsequence satisfied \(N_k:=\|\nabla u_k\|_2\to\infty\), division of the preceding inequality by \(N_k^2\) would yield
\begin{equation}
1-\frac{\lambda}{H_n}
\leq \frac{nC_1}{N_k^2}+\frac{n}{2^*}\frac{\varepsilon_k}{N_k}
\longrightarrow0,
\end{equation}
contradicting \(\lambda<H_n\). Thus the full sequence is bounded in \(H_0^1(\Omega)\).

Boundedness in the Hilbert space \(H_0^1(\Omega)\) supplies a subsequence converging weakly to some \(u\). Rellich's theorem, applied on the bounded domain \(\Omega\), yields strong convergence in \(L^q(\Omega)\) for every fixed \(1\leq q<2^*\) after passage to another subsequence. Indeed, the embedding is compact when \(q<2^*\), and the strong \(L^2\)-limit must agree with the weak \(H_0^1\)-limit. A further subsequence converges almost everywhere. Applying the same construction to an arbitrary starting subsequence proves the stated relative compactness.

The equation satisfied by \(u\) is identified next. Fix \(\varphi\in C_c^\infty(\Omega)\). Weak convergence in \(H_0^1(\Omega)\) yields
\begin{equation}
\int_\Omega\nabla u_k\cdot\nabla\varphi dx
\longrightarrow
\int_\Omega\nabla u\cdot\nabla\varphi dx.
\end{equation}
Lemma \ref{ch04:lem:hardy-pairing}, with the smooth compactly supported function \(\varphi\) in place of \(f\), yields
\begin{equation}
\int_\Omega\frac{u_k\varphi}{|x|^2}dx
\longrightarrow
\int_\Omega\frac{u\varphi}{|x|^2}dx.
\end{equation}

For the nonlinear term, set \(f_k=|u_k|^{2^*-2}u_k\) and \(f=|u|^{2^*-2}u\). Since
\begin{equation}
\frac{2^*}{2^*-1}(2^*-1)=2^*,
\end{equation}
the Sobolev embedding and the boundedness of \(u_k\) imply that \(f_k\) is bounded in \(L^{2^*/(2^*-1)}(\Omega)\). Because \(2^*/(2^*-1)>1\), this bound also yields uniform integrability in \(L^1(\Omega)\): for every measurable \(E\subset\Omega\),
\begin{equation}
\int_E|f_k|dx
\leq |E|^{1/2^*}\|f_k\|_{2^*/(2^*-1)}
\end{equation}
by H\"older's inequality, and the right-hand side is small uniformly in \(k\) when \(|E|\) is small. Along the almost-everywhere convergent subsequence, the functions \(f_k\) converge to \(f\) almost everywhere. Vitali's convergence theorem therefore yields \(f_k\to f\) in \(L^1(\Omega)\). In particular, since \(\varphi\) is bounded,
\begin{equation}
\left|\int_\Omega(f_k-f)\varphi dx\right|
\leq \|\varphi\|_\infty\|f_k-f\|_1
\longrightarrow0.
\end{equation}
Combining the three convergences shows that, for every \(\varphi\in C_c^\infty(\Omega)\),
\begin{equation}
\begin{aligned}
0&=\lim_{k\to\infty}\langle J_\lambda'(u_k),\varphi\rangle\\
&=\int_\Omega\left(\nabla u\cdot\nabla\varphi
-\lambda\frac{u\varphi}{|x|^2}
-|u|^{2^*-2}u\varphi\right)dx.
\end{aligned}
\end{equation}
Here the first limit also follows from
\(\left|\langle J_\lambda'(u_k),\varphi\rangle\right|
\leq\varepsilon_k\|\nabla\varphi\|_2\).
All terms in the limiting identity are continuous under approximation of \(\varphi\) in \(H_0^1(\Omega)\), with the nonlinear term estimated in \(L^{2^*/(2^*-1)}\). Density of \(C_c^\infty(\Omega)\) hence yields the same identity for every \(\varphi\in H_0^1(\Omega)\); therefore \(u\) is a weak solution of \eqref{ch04:eq:equation}.

It remains to prove \eqref{ch04:eq:q-wlsc}. Let \(b_\lambda\) be the bilinear form associated with \(Q_\lambda\). Expanding \(Q_\lambda(u_k)\) around \(u\) yields
\begin{equation}
Q_\lambda(u_k)=Q_\lambda(u)+Q_\lambda(u_k-u)
+2b_\lambda(u_k-u,u).
\end{equation}
Weak convergence makes the gradient part of \(b_\lambda(u_k-u,u)\) tend to zero, and Lemma \ref{ch04:lem:hardy-pairing} makes its Hardy part tend to zero. Moreover, \eqref{ch04:eq:coercive} yields \(Q_\lambda(u_k-u)\geq0\). Taking \(\liminf\) in the expansion therefore yields
\begin{equation}
\liminf_{k\to\infty}Q_\lambda(u_k)
\geq Q_\lambda(u),
\end{equation}
which completes the proof.
\end{proof}

\begin{corollary}\label{ch04:cor:solution-energy}
Every nonzero weak solution \(v\) of \eqref{ch04:eq:equation} satisfies
\begin{equation*}
Q_\lambda(v)=\|v\|_{2^*}^{2^*},\qquad
J_\lambda(v)=\frac1nQ_\lambda(v)\geq c_\lambda.
\end{equation*}
Equality in the last inequality holds if and only if \(Q_\lambda(v)=S_\lambda\|v\|_{2^*}^2\), namely precisely when the weak solution \(v\) itself realizes \(S_\lambda\).
\end{corollary}
\begin{proof}
By density, we may use \(v\) itself as a test function in the weak formulation of \eqref{ch04:eq:equation}. More explicitly, if \(\varphi_j\in C_c^\infty(\Omega)\) converges to \(v\) in \(H_0^1(\Omega)\), then the gradient and Hardy pairings converge by Lemma \ref{ch04:lem:hardy-pairing}, while Sobolev and H\"older yield
\begin{equation}
\left|\int_\Omega |v|^{2^*-2}v(\varphi_j-v)dx\right|
\leq \|v\|_{2^*}^{2^*-1}\|\varphi_j-v\|_{2^*}
\longrightarrow0.
\end{equation}
Thus testing with \(v\) is justified and yields
\begin{equation}
Q_\lambda(v)=\|v\|_{2^*}^{2^*}.
\end{equation}
Write \(B=\|v\|_{2^*}^{2^*}\). Since \(v\neq0\) and \(Q_\lambda\) is coercive, the number \(B=Q_\lambda(v)\) is strictly positive. The definition of \(S_\lambda\), followed by the identity \(Q_\lambda(v)=B\), yields
\begin{equation}
S_\lambda B^{2/2^*}\leq Q_\lambda(v)=B.
\end{equation}
Division by the positive number \(B^{2/2^*}\) yields
\begin{equation}
S_\lambda\leq B^{1-2/2^*}=B^{2/n},
\end{equation}
where the exponent follows from \(2^*=2n/(n-2)\). Hence \(B\geq S_\lambda^{n/2}\).

On the other hand, the critical-point identity reduces the energy to
\begin{equation}
J_\lambda(v)
=\left(\frac12-\frac1{2^*}\right)B
=\frac1nB
=\frac1nQ_\lambda(v).
\end{equation}
Combining this expression with \(B\geq S_\lambda^{n/2}\) proves \(J_\lambda(v)\geq c_\lambda\). If equality holds, every inequality above must be an equality, and in particular
\begin{equation}
Q_\lambda(v)=S_\lambda B^{2/2^*}
=S_\lambda\|v\|_{2^*}^2.
\end{equation}
Thus \(v\) realizes \(S_\lambda\). Conversely, if \(Q_\lambda(v)=S_\lambda\|v\|_{2^*}^2\), the critical-point identity yields \(Q_\lambda(v)=B\), and hence \(B^{2/n}=S_\lambda\). Substitution into \(J_\lambda(v)=B/n\) yields \(J_\lambda(v)=c_\lambda\). Multiplication by a nonzero scalar preserves the quotient, although it need not preserve the weak-solution condition. Thus the equality criterion above concerns the weak solution itself.
\end{proof}
\section{Concentration measures and energy quantization}\label{ch04:sec:measures}
Weak convergence determines the regular part of a Palais--Smale sequence; the remainder requires its own quadratic-form and critical-mass measures. Their equality is the algebraic input for the energy decomposition.

\subsection{Measure limits for the remainder}\label{ch04:subsec:remainder}
Fix the weak limit \(u\) supplied by Theorem \ref{ch04:thm:ps-weak} and set \(w_k=u_k-u\). Extend functions in \(H_0^1(\Omega)\) by zero, so that all measures can be regarded as finite Radon measures on the compact set \(\overline\Omega\). After another subsequence, define
\begin{equation}\label{ch04:eq:zeta-nu}
\left(|\nabla w_k|^2-\lambda\frac{w_k^2}{|x|^2}\right)dx
\stackrel{*}{\rightharpoonup}\zeta,
\qquad
|w_k|^{2^*}dx\stackrel{*}{\rightharpoonup}\nu.
\end{equation}
Here \(\zeta\) is a signed Radon measure and \(\nu\) is nonnegative. Uniform total-variation bounds follow from \eqref{ch04:eq:hardy}, \eqref{ch04:eq:coercive}, and the Sobolev inequality.

The Br\'ezis--Lieb lemma \citep{ch04:BrezisLieb1983} applies because \(u_k\) is bounded in \(L^{2^*}(\Omega)\) and converges almost everywhere. More explicitly, its strong \(L^1\)-conclusion yields
\begin{equation*}
h_k:=|u_k|^{2^*}-|u|^{2^*}-|w_k|^{2^*},
\qquad
\|h_k\|_{L^1(\Omega)}\longrightarrow0 .
\end{equation*}
Multiplication by a bounded continuous function preserves this conclusion, since
\begin{equation*}
\left|\int_\Omega\Phi h_k\,dx\right|
\leq\|\Phi\|_{L^\infty(\overline\Omega)}\|h_k\|_{L^1(\Omega)}
\longrightarrow0 .
\end{equation*}
The weighted form used below is therefore
\begin{equation}\label{ch04:eq:weighted-BL}
\int_\Omega \Phi\left(|u_k|^{2^*}-|u|^{2^*}-|w_k|^{2^*}\right)dx\longrightarrow0
\qquad(\Phi\in C(\overline\Omega)).
\end{equation}
The choice \(\Phi=1\) yields the energy decomposition
\begin{equation}\label{ch04:eq:BL-energy}
\int_\Omega|u_k|^{2^*}dx
=\int_\Omega|u|^{2^*}dx+\int_\Omega|w_k|^{2^*}dx+o(1).
\end{equation}
Similarly, polarization of the quadratic form yields the exact identity
\begin{equation*}
Q_\lambda(u_k)=Q_\lambda(u)+Q_\lambda(w_k)
+2b_\lambda(w_k,u),
\end{equation*}
where
\begin{equation*}
b_\lambda(w_k,u)
=\int_\Omega\nabla w_k\cdot\nabla u\,dx
-\lambda\int_\Omega\frac{w_ku}{|x|^2}\,dx .
\end{equation*}
The first integral tends to zero because \(\nabla w_k\rightharpoonup0\) in \(L^2(\Omega)\), and the second tends to zero by Lemma \ref{ch04:lem:hardy-pairing}. Consequently,
\begin{equation}\label{ch04:eq:Q-split}
Q_\lambda(u_k)=Q_\lambda(u)+Q_\lambda(w_k)+o(1).
\end{equation}

\begin{proposition}\label{ch04:prop:zeta-equals-nu}
For every \(\varphi\in C_c^\infty(\chDR^n)\), we have
\begin{equation}\label{ch04:eq:zeta-nu-pairing}
\int_{\overline\Omega}\varphi^2d\zeta
=\int_{\overline\Omega}\varphi^2d\nu.
\end{equation}
Hence \(\zeta=\nu\) as Radon measures on \(\overline\Omega\); in particular, the measure \(\zeta\) is nonnegative.
\end{proposition}
\begin{proof}
Fix \(\varphi\in C_c^\infty(\chDR^n)\). Multiplication by \(\varphi^2\) preserves \(H_0^1(\Omega)\); hence both \(\varphi^2u_k\) and \(\varphi^2u\) are admissible test functions. Their \(H_0^1\)-norms are uniformly bounded because
\begin{equation}
\nabla(\varphi^2u_k)
=\varphi^2\nabla u_k+2\varphi u_k\nabla\varphi,
\end{equation}
the gradients of \(u_k\) are bounded in \(L^2\), and \(u_k\) is bounded in \(L^2\). The Palais--Smale condition therefore yields
\begin{equation}
\left|\langle J_\lambda'(u_k),\varphi^2u_k\rangle\right|
\leq \|J_\lambda'(u_k)\|_{H^{-1}}
\|\nabla(\varphi^2u_k)\|_2
\longrightarrow0.
\end{equation}
Since \(u\) is a weak solution, the pairing \(\langle J_\lambda'(u),\varphi^2u\rangle\) vanishes. Subtracting this identity from the preceding limit yields
\begin{equation}\label{ch04:eq:pairing-difference-detail}
\langle J_\lambda'(u_k),\varphi^2u_k\rangle
-\langle J_\lambda'(u),\varphi^2u\rangle
\longrightarrow0.
\end{equation}

The quadratic part of the left-hand side is evaluated as follows. For any \(v\in H_0^1(\Omega)\),
\begin{equation}
\int_\Omega\nabla v\cdot\nabla(\varphi^2v)dx
=\int_\Omega\varphi^2|\nabla v|^2dx
+2\int_\Omega\varphi v\nabla\varphi\cdot\nabla v\,dx.
\end{equation}
Application of this formula to \(u_k\) and \(u\), followed by substitution of \(u_k=u+w_k\), produces the quadratic contribution
\begin{equation}
\begin{aligned}
&\int_\Omega\varphi^2
\left(|\nabla u_k|^2-\lambda\frac{u_k^2}{|x|^2}\right)dx
-\int_\Omega\varphi^2
\left(|\nabla u|^2-\lambda\frac{u^2}{|x|^2}\right)dx\\
&\qquad=\int_\Omega\varphi^2
\left(|\nabla w_k|^2-\lambda\frac{w_k^2}{|x|^2}\right)dx
+2b_\lambda(w_k,u;\varphi^2),
\end{aligned}
\end{equation}
where \(b_\lambda(w_k,u;\varphi^2)\) denotes the weighted mixed term
\begin{equation}
\int_\Omega\varphi^2
\left(\nabla w_k\cdot\nabla u-\lambda\frac{w_ku}{|x|^2}\right)dx.
\end{equation}
The gradient mixed term tends to zero by weak convergence, and the Hardy mixed term tends to zero by Lemma \ref{ch04:lem:hardy-pairing}. The remaining weighted square converges to \(\int_{\overline\Omega}\varphi^2d\zeta\) by \eqref{ch04:eq:zeta-nu}.

The cutoff cross terms are
\begin{equation}
\begin{aligned}
&2\int_\Omega\varphi u_k\nabla\varphi\cdot\nabla u_k dx
-2\int_\Omega\varphi u\nabla\varphi\cdot\nabla u dx\\
&\qquad=2\int_\Omega\varphi w_k\nabla\varphi\cdot\nabla u dx
+2\int_\Omega\varphi u\nabla\varphi\cdot\nabla w_k dx
+2\int_\Omega\varphi w_k\nabla\varphi\cdot\nabla w_k dx.
\end{aligned}
\end{equation}
The first term tends to zero because \(w_k\to0\) in \(L^2\) and \(\nabla u\) is fixed in \(L^2\). The second tends to zero because \(\nabla w_k\rightharpoonup0\) in \(L^2\). For the third, Cauchy--Schwarz yields
\begin{equation}
\left|\int_\Omega\varphi w_k\nabla\varphi\cdot\nabla w_k dx\right|
\leq \|\varphi\nabla\varphi\|_\infty
\|w_k\|_2\|\nabla w_k\|_2
\longrightarrow0,
\end{equation}
since the gradient norms are bounded. Thus the quadratic part of \eqref{ch04:eq:pairing-difference-detail} converges to \(\int_{\overline\Omega}\varphi^2d\zeta\); every cutoff contribution vanishes in the limit.

The nonlinear part is
\begin{equation}
\int_\Omega\varphi^2|u_k|^{2^*}dx
-\int_\Omega\varphi^2|u|^{2^*}dx.
\end{equation}
The weighted Br\'ezis--Lieb identity \eqref{ch04:eq:weighted-BL}, applied with \(\Phi=\varphi^2\), shows that this difference equals
\begin{equation}
\int_\Omega\varphi^2|w_k|^{2^*}dx+o(1)
\longrightarrow\int_{\overline\Omega}\varphi^2d\nu.
\end{equation}
Taking the limit in \eqref{ch04:eq:pairing-difference-detail} now yields
\begin{equation}
0=\int_{\overline\Omega}\varphi^2d\zeta
-\int_{\overline\Omega}\varphi^2d\nu,
\end{equation}
which is \eqref{ch04:eq:zeta-nu-pairing}.

To deduce equality of measures from equality on squares, let \(\varphi,\psi\in C_c^\infty(\chDR^n)\). Polarization yields
\begin{equation}
\varphi\psi
=\frac14(\varphi+\psi)^2-\frac14(\varphi-\psi)^2.
\end{equation}
The pairing identity therefore holds for every product \(\varphi\psi\), and hence for the algebra generated by smooth cutoff functions. This algebra contains the constants, as one may choose \(\varphi=1\) on \(\overline\Omega\), and it separates points by choosing disjoint neighborhoods and smooth bump functions. Stone--Weierstrass therefore makes it dense in \(C(\overline\Omega)\). Since \(\zeta\) and \(\nu\) are finite Radon measures, their continuous linear functionals agree on this dense subspace and consequently on all of \(C(\overline\Omega)\). Thus \(\zeta=\nu\), and nonnegativity of \(\nu\) implies nonnegativity of \(\zeta\).
\end{proof}

\begin{remark}\label{ch04:rem:signed-measure}
The pairing identity in the Hardy problem is formulated with the full quadratic-form measure \(\zeta\). This formulation retains Hardy-mass concentration at the origin and yields a nonnegative limit measure.
\end{remark}

\subsection{A reverse H\"older inequality and its measure consequence}\label{ch04:subsec:reverse-holder}
The same cutoff calculation that produces \(\zeta\) converts the Hardy--Sobolev inequality into a reverse H\"older inequality for \(\nu\).
\begin{lemma}\label{ch04:lem:reverse-holder}
For every \(\varphi\in C_c^\infty(\chDR^n)\), we have
\begin{equation}\label{ch04:eq:reverse-holder}
S_\lambda\left(\int_{\overline\Omega}|\varphi|^{2^*}d\nu\right)^{2/2^*}
\leq \int_{\overline\Omega}\varphi^2d\nu .
\end{equation}
\end{lemma}
\begin{proof}
For each \(k\), the product \(\varphi w_k\) belongs to \(H_0^1(\Omega)\): smooth multiplication preserves the Sobolev space, and approximation by compactly supported smooth functions preserves the zero boundary trace. The definition of \(S_\lambda\) therefore yields
\begin{equation}\label{ch04:eq:reverse-holder-prelimit}
S_\lambda\left(\int_\Omega|\varphi w_k|^{2^*}dx\right)^{2/2^*}
\leq Q_\lambda(\varphi w_k).
\end{equation}
The two sides converge separately.

By \eqref{ch04:eq:zeta-nu}, the critical integrals converge weakly to \(\nu\). Since \(|\varphi|^{2^*}\) is continuous on \(\overline\Omega\),
\begin{equation}
\int_\Omega|\varphi w_k|^{2^*}dx
\longrightarrow
\int_{\overline\Omega}|\varphi|^{2^*}d\nu.
\end{equation}
The function \(s\mapsto s^{2/2^*}\) is continuous on \([0,\infty)\); therefore the left-hand side of \eqref{ch04:eq:reverse-holder-prelimit} converges to the left-hand side of \eqref{ch04:eq:reverse-holder}.

For the right-hand side, the product rule yields
\begin{equation}
\nabla(\varphi w_k)=\varphi\nabla w_k+w_k\nabla\varphi.
\end{equation}
Expanding the squared gradient and collecting the Hardy term yields
\begin{equation}
\begin{aligned}
Q_\lambda(\varphi w_k)
={}&\int_\Omega\varphi^2
\left(|\nabla w_k|^2-\lambda\frac{w_k^2}{|x|^2}\right)dx\\
&+2\int_\Omega\varphi w_k\nabla\varphi\cdot\nabla w_kdx
+\int_\Omega w_k^2|\nabla\varphi|^2dx.
\end{aligned}
\end{equation}
The first term converges to \(\int_{\overline\Omega}\varphi^2d\zeta\) by the definition of \(\zeta\). The last term tends to zero because \(w_k\to0\) in \(L^2(\Omega)\) and \(|\nabla\varphi|^2\) is bounded. For the middle term, Cauchy--Schwarz yields
\begin{equation}
\left|2\int_\Omega\varphi w_k\nabla\varphi\cdot\nabla w_kdx\right|
\leq 2\|\varphi\nabla\varphi\|_\infty
\|w_k\|_2\|\nabla w_k\|_2.
\end{equation}
The sequence \(\|\nabla w_k\|_2\) is bounded, while \(\|w_k\|_2\to0\); hence this term also tends to zero. Taking limits in \eqref{ch04:eq:reverse-holder-prelimit} therefore yields
\begin{equation}
S_\lambda\left(\int_{\overline\Omega}|\varphi|^{2^*}d\nu\right)^{2/2^*}
\leq \int_{\overline\Omega}\varphi^2d\zeta.
\end{equation}
Proposition \ref{ch04:prop:zeta-equals-nu} replaces the right-hand integral by \(\int_{\overline\Omega}\varphi^2d\nu\), completing the proof.
\end{proof}

The reverse H\"older inequality yields a local mass dichotomy on balls.
\begin{lemma}\label{ch04:lem:atomic}
Let \(\nu\) be a finite nonnegative Radon measure on \(\overline\Omega\) satisfying \eqref{ch04:eq:reverse-holder}. Then
\begin{equation*}
\nu=\sum_{j=1}^N\nu_j\delta_{x_j},
\qquad x_j\in\overline\Omega,
\qquad \nu_j\geq S_\lambda^{n/2},
\end{equation*}
where \(N\) is finite and may be zero.
\end{lemma}
\begin{proof}
Fix \(x\in\overline\Omega\) and a radius \(r>0\) such that \(\nu(\partial B_r(x))=0\). For \(\eta>0\) small, choose \(\varphi_\eta\in C_c^\infty(\chDR^n)\) with
\begin{equation}
0\leq\varphi_\eta\leq1,
\qquad
\varphi_\eta=1\ \text{on }B_r(x),
\qquad
\supp\varphi_\eta\subset B_{r+\eta}(x).
\end{equation}
Such a function can be obtained by mollifying a radial function that decreases from one to zero in the annulus \(B_{r+\eta}(x)\setminus B_r(x)\). Applying \eqref{ch04:eq:reverse-holder} to \(\varphi_\eta\) yields
\begin{equation}
S_\lambda
\left(\int_{\overline\Omega}|\varphi_\eta|^{2^*}d\nu\right)^{2/2^*}
\leq \int_{\overline\Omega}\varphi_\eta^2d\nu.
\end{equation}
The bounds on \(\varphi_\eta\) imply
\begin{equation}
\nu(B_r(x)\cap\overline\Omega)
\leq \int_{\overline\Omega}|\varphi_\eta|^{2^*}d\nu,
\qquad
\int_{\overline\Omega}\varphi_\eta^2d\nu
\leq \nu(B_{r+\eta}(x)\cap\overline\Omega).
\end{equation}
For brevity, write \(\nu(E)\) instead of \(\nu(E\cap\overline\Omega)\). Then
\begin{equation}
S_\lambda\nu(B_r(x))^{2/2^*}
\leq \nu(B_{r+\eta}(x)).
\end{equation}
As \(\eta\downarrow0\), finite additivity from above and \(\nu(\partial B_r(x))=0\) yield \(\nu(B_{r+\eta}(x))\to\nu(B_r(x))\). Hence
\begin{equation}\label{ch04:eq:local-ball-mass}
S_\lambda\nu(B_r(x))^{2/2^*}\leq\nu(B_r(x)).
\end{equation}

If \(x\in\supp\nu\), every ball \(B_r(x)\) has positive \(\nu\)-mass. Division in \eqref{ch04:eq:local-ball-mass} therefore yields
\begin{equation}
\nu(B_r(x))\geq
S_\lambda^{1/(1-2/2^*)}
=S_\lambda^{n/2}.
\end{equation}
The radii with \(\nu(\partial B_r(x))>0\) are at most countable: the boundary spheres are disjoint for distinct radii, and a finite measure can assign positive mass to at most countably many disjoint sets. Thus continuity radii are dense, and the preceding lower bound holds along a sequence \(r_\ell\downarrow0\).

If \(\nu(\{x\})=0\), continuity of the finite measure from above would yield
\begin{equation}
\lim_{\ell\to\infty}\nu(B_{r_\ell}(x))
=\nu(\{x\})=0,
\end{equation}
contradicting the uniform positive lower bound. Therefore every \(x\in\supp\nu\) is an atom and \(\nu(\{x\})\geq S_\lambda^{n/2}\).

Finiteness now follows by counting. If \(x_1,\ldots,x_N\) are distinct points in the support, pairwise disjoint small balls around them yield
\begin{equation}
N S_\lambda^{n/2}
\leq \sum_{j=1}^N\nu(\{x_j\})
\leq \nu(\overline\Omega)<\infty.
\end{equation}
Thus \(N\leq\nu(\overline\Omega)S_\lambda^{-n/2}\), independently of the chosen points. The support is therefore a finite set \(\{x_1,\ldots,x_N\}\), possibly empty. By definition of the support, the relatively open set \(\overline\Omega\setminus\{x_1,\ldots,x_N\}\) has zero \(\nu\)-mass. Consequently, only the point masses at the \(x_j\) remain. Writing \(\nu_j=\nu(\{x_j\})\), we obtain
\begin{equation}
\nu=\sum_{j=1}^N\nu_j\delta_{x_j},
\qquad \nu_j\geq S_\lambda^{n/2},
\end{equation}
as claimed.
\end{proof}

\subsection{Energy identities and compactness alternatives}\label{ch04:subsec:quantization}
The measure gap converts directly into an energy gap.
\begin{theorem}\label{ch04:thm:energy-decomposition}
Under the hypotheses of Theorem \ref{ch04:thm:ps-weak}, and after the subsequences above, there are finitely many atoms \((x_j,\nu_j)\) such that
\begin{equation}\label{ch04:eq:energy-decomposition}
\lim_{k\to\infty}Q_\lambda(w_k)=\sum_j\nu_j,
\qquad
c=J_\lambda(u)+\frac1n\sum_j\nu_j,
\qquad \nu_j\geq S_\lambda^{n/2}.
\end{equation}
Moreover, the remainder \(w_k\) converges to zero strongly in \(H_0^1(\Omega)\) if and only if no atom occurs.
\end{theorem}
\begin{proof}
The constant function \(1\) is continuous on the compact set \(\overline\Omega\). Hence the weak-* convergence in \eqref{ch04:eq:zeta-nu}, together with Proposition \ref{ch04:prop:zeta-equals-nu} and Lemma \ref{ch04:lem:atomic}, yields
\begin{equation}\label{ch04:eq:remainder-total-mass-detail}
Q_\lambda(w_k)
=\int_{\overline\Omega}1\,d\zeta_k
\longrightarrow \zeta(\overline\Omega)
=\nu(\overline\Omega)
=\sum_j\nu_j,
\end{equation}
where \(\zeta_k=(|\nabla w_k|^2-\lambda w_k^2/|x|^2)dx\). The same weak-* convergence yields
\begin{equation}\label{ch04:eq:remainder-critical-total-detail}
\int_\Omega|w_k|^{2^*}dx
\longrightarrow\nu(\overline\Omega)
=\sum_j\nu_j.
\end{equation}

By \eqref{ch04:eq:Q-split} and \eqref{ch04:eq:BL-energy}, the energy expands as
\begin{equation}
\begin{aligned}
J_\lambda(u_k)
={}&\frac12Q_\lambda(u)+\frac12Q_\lambda(w_k)
-\frac1{2^*}\int_\Omega|u|^{2^*}dx\\
&-\frac1{2^*}\int_\Omega|w_k|^{2^*}dx+o(1).
\end{aligned}
\end{equation}
The terms involving only \(u\) combine to \(J_\lambda(u)\). Taking \(k\to\infty\) and using \eqref{ch04:eq:remainder-total-mass-detail}--\eqref{ch04:eq:remainder-critical-total-detail}, we obtain
\begin{equation}
\begin{aligned}
c
&=J_\lambda(u)+\left(\frac12-\frac1{2^*}\right)\sum_j\nu_j\\
&=J_\lambda(u)+\frac1n\sum_j\nu_j.
\end{aligned}
\end{equation}
The lower bound \(\nu_j\geq S_\lambda^{n/2}\) has already been proved in Lemma \ref{ch04:lem:atomic}. This establishes all three identities and inequalities in \eqref{ch04:eq:energy-decomposition}.

Finally, coercivity yields
\begin{equation}
0\leq \left(1-\frac{\lambda}{H_n}\right)
\|\nabla w_k\|_2^2
\leq Q_\lambda(w_k).
\end{equation}
If no atom occurs, \eqref{ch04:eq:remainder-total-mass-detail} says \(Q_\lambda(w_k)\to0\), and the preceding inequality proves \(w_k\to0\) strongly in \(H_0^1(\Omega)\). Conversely, if \(w_k\to0\) strongly, Sobolev and Hardy continuity yield \(Q_\lambda(w_k)\to0\). The limit in \eqref{ch04:eq:remainder-total-mass-detail} is then zero; therefore the finite sum \(\sum_j\nu_j\) vanishes. Since every \(\nu_j\) is nonnegative, the sum must be empty. This proves the asserted equivalence.
\end{proof}
\begin{remark}\label{ch04:rem:atom-profile}
Theorem \ref{ch04:thm:energy-decomposition} quantifies lost mass at both interior and boundary points. Each atom retains its position and mass, while an interior Aubin--Talenti scale, a centered Hardy scale, and a boundary scale carry different geometric normalizations. Finer profile analysis can then assign the appropriate normalization at each atom.
\end{remark}

\begin{theorem}\label{ch04:thm:low-energy}
With the notation of Theorem \ref{ch04:thm:energy-decomposition}, the following conclusions hold.
\begin{enumerate}[label=\textup{(\roman*)}]
\item If \(c<c_\lambda\), then no atom occurs and \(u=0\); moreover, the energy \(c\) equals zero and the full sequence \(u_k\) converges strongly to zero.
\item If \(c=c_\lambda\), exactly one of two alternatives occurs: either there is no atom and \(u_k\) converges strongly to a nonzero least-energy solution, or \(u=0\) and there is one atom with \(\nu_1=S_\lambda^{n/2}\).
\item If \(c<2c_\lambda\), at most one atom occurs. If an atom is present, then \(u=0\) and \(\nu_1=nc\); if no atom is present, the sequence converges strongly to \(u\).
\end{enumerate}
\end{theorem}
\begin{proof}
Write \(E=J_\lambda(u)\), let \(N\) be the number of atoms, and order their masses as \(\nu_1,\ldots,\nu_N\). The energy identity and the atomic lower bound yield
\begin{equation}
c=E+\frac1n\sum_{j=1}^N\nu_j,
\qquad
\frac1n\nu_j\geq\frac1nS_\lambda^{n/2}=c_\lambda .
\end{equation}
Since \(u\) solves \eqref{ch04:eq:equation}, Corollary \ref{ch04:cor:solution-energy} yields the dichotomy
\begin{equation}\label{ch04:eq:weak-limit-energy-gap}
\text{either }u=0\text{ and }E=0,
\qquad\text{or }u\neq0\text{ and }E\geq c_\lambda .
\end{equation}
Indeed, the zero solution has zero energy, while every nonzero solution has energy at least \(c_\lambda\). In particular, the energy \(E\) is nonnegative, and consequently
\begin{equation}\label{ch04:eq:atom-count-by-energy}
c\geq E+Nc_\lambda\geq Nc_\lambda .
\end{equation}
These two inequalities determine all the alternatives.

For (i), suppose that \(c<c_\lambda\). If \(N\geq1\), then \eqref{ch04:eq:atom-count-by-energy} would imply \(c\geq c_\lambda\), contrary to the hypothesis. Hence \(N=0\), and the energy identity reduces to \(c=E\). The alternative \(E\geq c_\lambda\) in \eqref{ch04:eq:weak-limit-energy-gap} is again incompatible with \(c<c_\lambda\). Therefore \(u\) and \(E\) vanish; the energy \(c\) vanishes as well. Theorem \ref{ch04:thm:energy-decomposition} now shows that the remainder converges strongly to zero. Because \(u=0\), that remainder is \(u_k\) itself; the selected subsequence therefore converges strongly to zero.

It remains to pass from the selected subsequence to the full original sequence in this case. Suppose that the full sequence did not converge to zero in \(H_0^1(\Omega)\). Negating convergence would provide an \(\eta>0\) and indices \(k_\ell\to\infty\) such that
\begin{equation}
\|\nabla u_{k_\ell}\|_2\geq\eta
\qquad\text{for every }\ell .
\end{equation}
The sequence \(\{u_{k_\ell}\}\) still satisfies \(J_\lambda(u_{k_\ell})\to0\) and \(J_\lambda'(u_{k_\ell})\to0\). Applying Theorems \ref{ch04:thm:ps-weak} and \ref{ch04:thm:energy-decomposition}, followed by the argument in the preceding paragraph, to this sequence yields a further subsequence that converges strongly to zero. Along that further subsequence the gradient norms tend to zero, contradicting the uniform lower bound \(\eta\). Thus the full sequence converges strongly to zero.

For (ii), suppose that \(c=c_\lambda\). Estimate \eqref{ch04:eq:atom-count-by-energy} yields \(N\leq1\), since \(N\geq2\) would force \(c\geq2c_\lambda\). There are therefore only two cases.

If \(N=1\), the energy identity and the lower bound on \(\nu_1\) yield
\begin{equation}
c_\lambda=E+\frac1n\nu_1
\geq E+c_\lambda .
\end{equation}
Because \(E\geq0\), both inequalities must be equalities. Hence \(E=0\) and \(\nu_1=nc_\lambda=S_\lambda^{n/2}\). The dichotomy \eqref{ch04:eq:weak-limit-energy-gap} excludes a nonzero solution with zero energy; consequently \(u=0\).

If \(N=0\), then \(E=c=c_\lambda>0\). Thus \(u\neq0\), and Corollary \ref{ch04:cor:solution-energy} shows that \(u\) has the least possible energy among nonzero weak solutions. The same corollary also shows that \(u\) realizes \(S_\lambda\) up to a nonzero scalar multiple. Absence of atoms and Theorem \ref{ch04:thm:energy-decomposition} yield strong convergence of the selected sequence to \(u\). The two cases differ by the presence or absence of the atom; consequently, they are mutually exclusive and exhaustive.

For (iii), suppose finally that \(c<2c_\lambda\). If \(N\geq2\), then \eqref{ch04:eq:atom-count-by-energy} would yield \(c\geq2c_\lambda\), a contradiction. Hence \(N\leq1\). If \(N=0\), strong convergence to \(u\) follows directly from Theorem \ref{ch04:thm:energy-decomposition}.

Assume instead that \(N=1\). If \(u\) were nonzero, then \(E\geq c_\lambda\), and the energy identity together with \(c<2c_\lambda\) would imply
\begin{equation}
\frac1n\nu_1=c-E<2c_\lambda-c_\lambda=c_\lambda .
\end{equation}
This would mean \(\nu_1<S_\lambda^{n/2}\), contrary to the atomic lower bound. Therefore \(u=0\) and \(E=0\). Substitution into the energy identity now yields the exact mass formula
\begin{equation}
c=\frac1n\nu_1,
\qquad\text{hence}\qquad \nu_1=nc .
\end{equation}
This completes the last alternative.
\end{proof}

\section{Rescaling and layered scale geometry}\label{ch04:sec:scales}
We next separate a local profile's displacement from the Hardy center from its distance to the boundary. The two normalizations distinguish the corresponding regimes.

\subsection{Exact rescaling identities}\label{ch04:subsec:rescaling}
For \(x_k\in\Omega\) and \(\sigma_k>0\), define
\begin{equation*}
\Omega_k=\frac{\Omega-x_k}{\sigma_k},\qquad
w_k(y)=\sigma_k^{(n-2)/2}u_k(x_k+\sigma_k y).
\end{equation*}
Direct changes of variables yield
\begin{equation}\label{ch04:eq:scale-norms}
\int_{\Omega_k}|\nabla w_k|^2dy=\int_\Omega|\nabla u_k|^2dx,
\qquad
\int_{\Omega_k}|w_k|^{2^*}dy=\int_\Omega|u_k|^{2^*}dx.
\end{equation}
The Hardy term transforms according to
\begin{equation}\label{ch04:eq:hardy-scale}
\sigma_k^2\int_{\Omega_k}\frac{w_k(y)^2}{|x_k+\sigma_k y|^2}dy
=\int_{\Omega_k}\frac{w_k(y)^2}{|x_k/\sigma_k+y|^2}dy.
\end{equation}
These identities lead to the following exact statement.
\begin{proposition}\label{ch04:prop:rescaled-equation}
If \(u_k\) is a weak solution of \eqref{ch04:eq:equation}, then \(w_k\in H_0^1(\Omega_k)\) and
\begin{equation}\label{ch04:eq:rescaled-equation}
-\Delta w_k-\lambda\frac{w_k}{|a_k+y|^2}=|w_k|^{2^*-2}w_k
\quad\text{in }\Omega_k,
\qquad a_k=\frac{x_k}{\sigma_k}.
\end{equation}
For arbitrary \(u_k\in H_0^1(\Omega)\), define \(J_{\lambda,k}\) by replacing \(\Omega\) and \(|x|\) in \(J_\lambda\) by \(\Omega_k\) and \(|a_k+y|\). If
\begin{equation*}
\varphi(x)=\sigma_k^{-(n-2)/2}
\psi\left(\frac{x-x_k}{\sigma_k}\right),
\qquad \psi\in C_c^\infty(\Omega_k),
\end{equation*}
then
\begin{equation*}
\langle J_\lambda'(u_k),\varphi\rangle
=\langle J_{\lambda,k}'(w_k),\psi\rangle,
\qquad
\|J_{\lambda,k}'(w_k)\|_{H^{-1}(\Omega_k)}
=\|J_\lambda'(u_k)\|_{H^{-1}(\Omega)} .
\end{equation*}
\end{proposition}
\begin{proof}
Fix \(k\), and use the abbreviations
\begin{equation}
\sigma=\sigma_k,\qquad x_0=x_k,\qquad u=u_k,\qquad w=w_k,\qquad a=a_k .
\end{equation}
The change of variables is
\begin{equation}
x=x_0+\sigma y,
\qquad y=\frac{x-x_0}{\sigma},
\qquad dx=\sigma^n dy .
\end{equation}
By the definition of \(w\), the functions in the two variables are related by
\begin{equation}
u(x)=\sigma^{-(n-2)/2}w(y),
\qquad
\nabla u(x)=\sigma^{-n/2}\nabla w(y).
\end{equation}
The factor in the gradient identity is \(\sigma^{-(n-2)/2-1}=\sigma^{-n/2}\). Approximating \(u\) by smooth compactly supported functions and rescaling those approximants also shows that \(w\in H_0^1(\Omega_k)\); the zero boundary trace is preserved under this bijection.

Let \(\psi\in C_c^\infty(\Omega_k)\) and define the corresponding test function on \(\Omega\) by
\begin{equation}
\varphi(x)=\sigma^{-(n-2)/2}\psi\left(\frac{x-x_0}{\sigma}\right).
\end{equation}
Its support is \(x_0+\sigma\supp\psi\), which is compactly contained in \(\Omega\). Moreover, its gradient satisfies
\begin{equation}
\nabla\varphi(x)=\sigma^{-n/2}\nabla\psi(y).
\end{equation}
Consequently, the Jacobian and the two gradient factors satisfy
\begin{equation}
|\nabla u(x)|^2dx=|\nabla w(y)|^2dy,
\qquad
|\nabla\varphi(x)|^2dx=|\nabla\psi(y)|^2dy,
\end{equation}
because \(2(-n/2)+n=0\). In particular, the test-function map \(\psi\mapsto\varphi\) preserves the Dirichlet norm. A parallel computation yields
\begin{equation}
|u(x)|^{2^*}dx
=\sigma^{-(n-2)2^*/2+n}|w(y)|^{2^*}dy
=|w(y)|^{2^*}dy,
\end{equation}
where the exponent vanishes because \((n-2)2^*/2=n\). These calculations recover \eqref{ch04:eq:scale-norms}.

For the gradient pairing, the same exponent calculation yields
\begin{equation}\label{ch04:eq:rescaled-gradient-pairing}
\begin{aligned}
\int_\Omega\nabla u\cdot\nabla\varphi\,dx
&=\sigma^{-n/2}\sigma^{-n/2}\sigma^n
\int_{\Omega_k}\nabla w\cdot\nabla\psi\,dy\\
&=\int_{\Omega_k}\nabla w\cdot\nabla\psi\,dy .
\end{aligned}
\end{equation}
For the Hardy pairing, use \(|x|=|x_0+\sigma y|=\sigma|a+y|\). Then
\begin{equation}
\begin{aligned}
\int_\Omega\frac{u\varphi}{|x|^2}dx
&=\sigma^{-(n-2)}\sigma^n\sigma^{-2}
\int_{\Omega_k}\frac{w\psi}{|a+y|^2}dy\\
&=\int_{\Omega_k}\frac{w\psi}{|a+y|^2}dy,
\end{aligned}
\end{equation}
since \(-(n-2)+n-2=0\). This is also the pairing form of \eqref{ch04:eq:hardy-scale}. Finally, the nonlinear pairing has amplitude exponent
\begin{equation}
-\frac{n-2}{2}(2^*-1)-\frac{n-2}{2}
=-\frac{n-2}{2}2^*=-n.
\end{equation}
The Jacobian therefore cancels it exactly, and
\begin{equation}\label{ch04:eq:rescaled-nonlinear-pairing}
\begin{aligned}
\int_\Omega |u|^{2^*-2}u\varphi\,dx
&=\sigma^{-n}\sigma^n
\int_{\Omega_k}|w|^{2^*-2}w\psi\,dy\\
&=\int_{\Omega_k}|w|^{2^*-2}w\psi\,dy .
\end{aligned}
\end{equation}

Define the rescaled functional on \(H_0^1(\Omega_k)\) by
\begin{equation}
J_{\lambda,k}(w)=\frac12\int_{\Omega_k}
\left(|\nabla w|^2-\lambda\frac{w^2}{|a+y|^2}\right)dy
-\frac1{2^*}\int_{\Omega_k}|w|^{2^*}dy .
\end{equation}
Combining \eqref{ch04:eq:rescaled-gradient-pairing}--\eqref{ch04:eq:rescaled-nonlinear-pairing} yields the exact duality identity
\begin{equation}\label{ch04:eq:rescaled-derivative-pairing}
\langle J_\lambda'(u),\varphi\rangle_{H^{-1}(\Omega),H_0^1(\Omega)}
=\langle J_{\lambda,k}'(w),\psi\rangle_{H^{-1}(\Omega_k),H_0^1(\Omega_k)}.
\end{equation}
If \(J_\lambda'(u)=0\), the right-hand side vanishes for every \(\psi\in C_c^\infty(\Omega_k)\), which is precisely the weak form of \eqref{ch04:eq:rescaled-equation}. More generally, \eqref{ch04:eq:rescaled-derivative-pairing} is the asserted expression for the rescaled distribution. To identify the dual norms, denote the test-function map by \(T_\sigma\psi=\varphi\). Its inverse is
\begin{equation}
(T_\sigma^{-1}\varphi)(y)
=\sigma^{(n-2)/2}\varphi(x_0+\sigma y),
\end{equation}
and the same Jacobian calculation yields
\(\|\nabla(T_\sigma\psi)\|_{L^2(\Omega)}
=\|\nabla\psi\|_{L^2(\Omega_k)}\). Thus \(T_\sigma\) extends to a surjective isometry from \(H_0^1(\Omega_k)\) onto \(H_0^1(\Omega)\). Taking suprema over unit-norm test functions in \eqref{ch04:eq:rescaled-derivative-pairing} yields
\begin{equation}
\begin{aligned}
\|J_{\lambda,k}'(w)\|_{H^{-1}(\Omega_k)}
&=\sup_{\|\nabla\psi\|_2\leq1}
\langle J_{\lambda,k}'(w),\psi\rangle\\
&=\sup_{\|\nabla\varphi\|_2\leq1}
\langle J_\lambda'(u),\varphi\rangle
=\|J_\lambda'(u)\|_{H^{-1}(\Omega)} .
\end{aligned}
\end{equation}
The asymptotic Palais--Smale normalization is therefore invariant under critical rescaling.
\end{proof}

\subsection{The singularity ratio and the boundary ratio}\label{ch04:subsec:ratios}
The sequence \(a_k\) has a convergent subsequence in the compactified space \(\chDR^n\cup\{\infty\}\). Its three possible limits exhaust all centered and off-centered behaviors.
\begin{theorem}\label{ch04:thm:hardy-regimes}
Suppose that \(\sigma_k\to0\). After passage to a subsequence, exactly one of the following regimes holds:
\begin{enumerate}[label=\textup{(\alph*)}]
\item \(a_k\to0\), and \(\lambda/|a_k+y|^2\to\lambda/|y|^2\) locally away from \(y=0\);
\item \(a_k\to a\in\chDR^n\setminus\{0\}\), and \(\lambda/|a_k+y|^2\to\lambda/|a+y|^2\) locally away from \(y=-a\);
\item \(|a_k|\to\infty\), and \(\lambda/|a_k+y|^2\to0\) uniformly on every compact subset of \(\chDR^n\).
\end{enumerate}
Independently, the boundary ratio \(b_k=\chDdist(x_k,\partial\Omega)/\sigma_k\) has a subsequence converging to some \(b\in[0,\infty]\), and
\begin{equation*}
\chDdist(0,\partial\Omega_k)=b_k\longrightarrow b,
\qquad
\chDdist(y,\partial\Omega_k)\geq b_k-|y|
\quad(y\in\Omega_k).
\end{equation*}
If \(b=\infty\), then for every compact \(K\subset\chDR^n\) there is \(k_K\) such that \(K\subset\Omega_k\) and \(\chDdist(K,\partial\Omega_k)>1\) for all \(k\geq k_K\). If \(b<\infty\), then \(\chDdist(0,\partial\Omega_k)\to b\).
\end{theorem}
\begin{proof}
The first step extracts the singularity ratio. Every sequence in \(\chDR^n\) has a subsequence that either converges to a vector \(a\in\chDR^n\) or satisfies \(|a_k|\to\infty\). In the convergent case, the limit is either zero or nonzero. These mutually exclusive possibilities correspond to (a), (b), and (c). The coefficient convergence in each regime is verified below.

In case (a), let \(K\subset\chDR^n\setminus\{0\}\) be compact and set
\begin{equation}
r_K=\min_{y\in K}|y|>0,
\qquad R_K=\max_{y\in K}|y|<\infty .
\end{equation}
If \(|a_k|<r_K/2\), then \(|a_k+y|\geq r_K/2\) for every \(y\in K\). Direct subtraction yields
\begin{equation}
\begin{aligned}
\left|\frac1{|a_k+y|^2}-\frac1{|y|^2}\right|
&=\frac{\left||y|^2-|a_k+y|^2\right|}
{|a_k+y|^2|y|^2}\\
&=\frac{\left|2a_k\cdot y+|a_k|^2\right|}
{|a_k+y|^2|y|^2}\\
&\leq \frac{2R_K|a_k|+|a_k|^2}{(r_K/2)^2r_K^2}.
\end{aligned}
\end{equation}
The right-hand side tends to zero independently of \(y\in K\). Multiplication by the fixed number \(\lambda\) proves the locally uniform convergence asserted in (a).

In case (b), replace the excluded point \(0\) by \(-a\). For a compact set \(K\subset\chDR^n\setminus\{-a\}\), define \(d_K=\chDdist(K,-a)>0\). When \(|a_k-a|<d_K/2\), the reverse triangle inequality yields
\begin{equation}
|a_k+y|=|(a+y)+(a_k-a)|\geq d_K/2
\qquad(y\in K).
\end{equation}
Expanding \(|a_k+y|^2\) around \(|a+y|^2\) now yields
\begin{equation}
\begin{aligned}
\left|\frac1{|a_k+y|^2}-\frac1{|a+y|^2}\right|
&=\frac{\left|2(a_k-a)\cdot(a+y)+|a_k-a|^2\right|}
{|a_k+y|^2|a+y|^2}\\
&\leq C_K\left(|a_k-a|+|a_k-a|^2\right),
\end{aligned}
\end{equation}
where \(C_K\) depends only on \(K\) and \(a\). Hence the convergence is uniform on \(K\), proving (b).

In case (c), fix any compact \(K\) and choose \(R_K\) with \(K\subset B_{R_K}(0)\). If \(|a_k|\geq2R_K\), then, for every \(y\in K\),
\begin{equation}
|a_k+y|\geq|a_k|-|y|
\geq|a_k|-R_K\geq\frac{|a_k|}{2}.
\end{equation}
Consequently, the coefficient obeys
\begin{equation}
\sup_{y\in K}\frac{\lambda}{|a_k+y|^2}
\leq\frac{4\lambda}{|a_k|^2}\longrightarrow0.
\end{equation}
This proves the uniform local convergence in (c).

The boundary ratio is independent because its definition involves \(\chDdist(x_k,\partial\Omega)\), which does not enter \(a_k=x_k/\sigma_k\). Since \(b_k\geq0\), a further subsequence converges in the compact interval \([0,\infty]\) to some \(b\). Suppose first that \(b=\infty\), and let \(K\) be compact with \(K\subset B_R(0)\). If \(b_k>R+1\), then every \(y\in K\) satisfies \(|y|<b_k\). The inclusion \(B_{\chDdist(x_k,\partial\Omega)}(x_k)\subset\Omega\) therefore yields
\begin{equation}
x_k+\sigma_ky\in\Omega,
\qquad\text{equivalently}\qquad y\in\Omega_k.
\end{equation}
More quantitatively, the distance from \(x_k+\sigma_ky\) to the boundary is at least \(\chDdist(x_k,\partial\Omega)-\sigma_k|y|\). After division by \(\sigma_k\), this becomes
\begin{equation}
\chDdist(y,\partial\Omega_k)\geq b_k-|y|\geq b_k-R>1.
\end{equation}
Thus \(K\) is eventually contained in \(\Omega_k\) at distance greater than one from its boundary, proving the assertion in the infinite-boundary-ratio case.

If \(b<\infty\), the sequence \(b_k\) is bounded and
\begin{equation}
\chDdist(x_k,\partial\Omega)=\sigma_kb_k\longrightarrow0.
\end{equation}
At the same time, the exact identity
\begin{equation}
\chDdist(0,\partial\Omega_k)
=\frac{\chDdist(x_k,\partial\Omega)}{\sigma_k}
=b_k\longrightarrow b
\end{equation}
shows that the normalized boundary stays at finite distance from the origin of the rescaled variables. It therefore cannot disappear from every compact set as in the \(b=\infty\) case. This proves the boundary assertion.
\end{proof}

\begin{remark}\label{ch04:rem:halfspace}
After a boundary flattening and rotation, a finite-\(b\) limit is formulated in a half-space whose offset is determined by \(b\). The Dirichlet space on \(\chDR_+^n\) is the closure of \(C_c^\infty(\chDR_+^n)\), whose elements have zero trace on \(\partial\chDR_+^n\). It is not the closure of \(C_c^\infty(\overline{\chDR_+^n})\) without a trace condition.
\end{remark}

\begin{corollary}\label{ch04:cor:interior-limit}
Let \(u_k\) be weak solutions of \eqref{ch04:eq:equation}. Suppose that \(x_k\in\Omega\) satisfy \(x_k\to x_0\in\Omega\setminus\{0\}\), that \(\sigma_k>0\) satisfy \(\sigma_k\to0\) and \(|x_k|/\sigma_k\to\infty\), and define \(w_k\) and \(\Omega_k\) as in \eqref{ch04:eq:rescaled-equation}. Extend \(w_k\) by zero outside \(\Omega_k\). Then the limiting coefficient in \eqref{ch04:eq:rescaled-equation} vanishes on compact sets. If, in addition, there is \(w\in D^{1,2}(\chDR^n)\) such that
\[
\nabla w_k\rightharpoonup\nabla w\quad\text{in }L^2_{\mathrm{loc}}(\chDR^n),
\qquad
w_k\to w\quad\text{in }L^{2^*}_{\mathrm{loc}}(\chDR^n),
\]
then \(w\) is a weak solution of the unweighted Aubin--Talenti equation
\[
-\Delta w=|w|^{2^*-2}w\qquad\text{in }\chDR^n .
\]
\end{corollary}
\begin{proof}
The relation \(a_k=x_k/\sigma_k\) yields \(|a_k|=|x_k|/\sigma_k\to\infty\), which is precisely regime (c) of Theorem \ref{ch04:thm:hardy-regimes}. For every compact \(K\subset\chDR^n\), choose \(R_K\) with \(K\subset B_{R_K}(0)\). Once \(|a_k|\geq2R_K\), the estimate from regime (c) yields
\begin{equation}
\sup_{y\in K}\frac{\lambda}{|a_k+y|^2}
\leq\frac{4\lambda}{|a_k|^2}
=\frac{4\lambda\sigma_k^2}{|x_k|^2}\longrightarrow0.
\end{equation}
The Hardy coefficient therefore vanishes uniformly on every compact \(K\).

The same hypotheses also place the local problem in the interior regime. Put \(d_0=\chDdist(x_0,\partial\Omega)>0\). Since \(x_k\to x_0\), eventually \(\chDdist(x_k,\partial\Omega)\geq d_0/2\), and hence
\begin{equation}
b_k=\frac{\chDdist(x_k,\partial\Omega)}{\sigma_k}
\geq\frac{d_0}{2\sigma_k}\longrightarrow\infty .
\end{equation}
Theorem \ref{ch04:thm:hardy-regimes} therefore shows that every fixed compact \(y\)-set lies compactly inside \(\Omega_k\) for all sufficiently large \(k\).

For a fixed \(\psi\in C_c^\infty(\chDR^n)\), its support is consequently an admissible test-function support in \(\Omega_k\) eventually. On that support,
\begin{equation}
\left|\int_{\Omega_k}\lambda\frac{w_k\psi}{|a_k+y|^2}dy\right|
\leq \left(\sup_{\supp\psi}\frac{\lambda}{|a_k+y|^2}\right)
\int_{\chDR^n}|w_k\psi|dy .
\end{equation}
Under the additional convergence hypotheses, the gradient pairing converges by weak \(L^2\)-convergence on \(\supp\psi\). Moreover, strong convergence in \(L^{2^*}(\supp\psi)\) yields
\begin{equation}
|w_k|^{2^*-2}w_k\longrightarrow |w|^{2^*-2}w
\qquad\text{in }L^{(2^*)'}(\supp\psi),
\end{equation}
because the map \(z\mapsto|z|^{2^*-2}z\) is continuous from \(L^{2^*}\) to \(L^{(2^*)'}\). In particular, the integral \(\int|w_k\psi|\,dy\) remains bounded, and the nonlinear pairings converge. The preceding estimate therefore shows that the Hardy pairing tends to zero, while the gradient and nonlinear terms retain their critical normalization in \eqref{ch04:eq:rescaled-derivative-pairing}. Passing to the limit yields
\begin{equation}
\int_{\chDR^n}\nabla w\cdot\nabla\psi\,dy
=\int_{\chDR^n}|w|^{2^*-2}w\psi\,dy .
\end{equation}
Since \(\psi\in C_c^\infty(\chDR^n)\) is arbitrary, this is precisely the weak form of the unweighted Aubin--Talenti equation.
\end{proof}

\subsection{Atomic scale normalization}\label{ch04:subsec:atomic-scale}
The concentration function converts a measure atom into an exact sequence of critical scales. The mass normalization below is an identity for every sufficiently large index, not merely a subsequential lower bound.
\begin{theorem}\label{ch04:thm:atomic-scale}
Under the hypotheses and subsequential conventions of Theorem \ref{ch04:thm:energy-decomposition}, let $x_0\in\overline\Omega$ be an atom of $\nu$ with $\nu_0=\nu(\{x_0\})>0$, and fix $\tau\in(0,\nu_0)$. There exist $\sigma_k>0$ with $\sigma_k\to0$ such that, for
\begin{equation}\label{ch04:eq:atomic-profile-definition}
\widehat w_k(y)=\sigma_k^{(n-2)/2}w_k(x_0+\sigma_ky),
\qquad
\Omega_{0,k}=\frac{\Omega-x_0}{\sigma_k},
\end{equation}
one has
\begin{equation}\label{ch04:eq:atomic-mass}
\int_{\Omega_{0,k}\cap B_1(0)}|\widehat w_k|^{2^*}dy=\tau
\end{equation}
for every sufficiently large $k$, and
\begin{equation}\label{ch04:eq:atomic-gradient}
\int_{\chDR^n}|\nabla\widehat w_k|^2dy
=\int_\Omega|\nabla w_k|^2dx\leq C .
\end{equation}
In addition, the rescaled Hardy coefficient and the boundary ratio obey the following exhaustive alternatives.
\begin{enumerate}[label=\textup{(\alph*)}]
\item If $x_0=0$, then $x_0/\sigma_k=0$, the coefficient is $\lambda/|y|^2$, and
\[
\frac{\chDdist(x_0,\partial\Omega)}{\sigma_k}\longrightarrow+\infty .
\]
\item If $x_0\in\Omega\setminus\{0\}$, then $|x_0|/\sigma_k\to+\infty$, the coefficient $\lambda/|x_0/\sigma_k+y|^2$ tends to zero uniformly on compact sets, and the same boundary ratio tends to $+\infty$.
\item If $x_0\in\partial\Omega$, then $x_0\neq0$, the coefficient tends to zero uniformly on compact sets as in part \textup{(b)}, and the boundary ratio is identically zero.
\end{enumerate}
\end{theorem}
\begin{proof}
The scales are first constructed from the critical concentration function. Extend $w_k$ by zero outside $\Omega$ and define
\begin{equation}
F_k(r)=\int_{B_r(x_0)}|w_k|^{2^*}dx,
\qquad r\geq0 .
\end{equation}
For each fixed $k$, the function $F_k$ is continuous. Indeed, if $r_\ell\uparrow r$, then continuity from below yields
\begin{equation}
F_k(r_\ell)\longrightarrow
\int_{\bigcup_\ell B_{r_\ell}(x_0)}|w_k|^{2^*}dx
=F_k(r).
\end{equation}
If $r_\ell\downarrow r$, then
\begin{equation}
0\leq F_k(r_\ell)-F_k(r)
\leq\int_{B_{r_1}(x_0)}
\mathbf 1_{\{|x-x_0|>r,\ |x-x_0|\leq r_\ell\}}
|w_k|^{2^*}dx\longrightarrow0
\end{equation}
by dominated convergence. The same two calculations prove continuity at $r=0$, where $F_k(0)=0$.

Let $R_0=\operatorname{diam}(\Omega)+1$. Since $x_0\in\overline\Omega$, the domain $\Omega$ is contained in $B_{R_0}(x_0)$. Consequently, the total mass at \(R_0\) is
\begin{equation}
F_k(R_0)=\int_\Omega|w_k|^{2^*}dx .
\end{equation}
Equation \eqref{ch04:eq:remainder-critical-total-detail} therefore yields
\begin{equation}\label{ch04:eq:atomic-total-mass-limit}
F_k(R_0)\longrightarrow\nu(\overline\Omega)
=\sum_j\nu_j\geq\nu_0>\tau .
\end{equation}
For every sufficiently large $k$, we thus have $F_k(R_0)>\tau$. Since $F_k(0)=0$ and $F_k$ is continuous at zero, there is $r_k>0$ such that $F_k(r)<\tau$ for $0\leq r\leq r_k$. Consequently, the set
\begin{equation}
\mathcal R_k:=\{r\in(0,R_0):F_k(r)=\tau\}
\end{equation}
is nonempty, closed in $(0,R_0)$, and bounded below by $r_k>0$. Put $\sigma_k=\inf\mathcal R_k$. A minimizing sequence in $\mathcal R_k$ remains in the compact interval $[r_k,R_0]$; continuity of $F_k$ therefore yields
\begin{equation}\label{ch04:eq:atomic-selection-identity}
F_k(\sigma_k)=\tau,
\qquad 0<r_k\leq\sigma_k<R_0 .
\end{equation}
Moreover, minimality yields $F_k(r)<\tau$ for every $0<r<\sigma_k$, a fact used to compare $\sigma_k$ with arbitrary fixed radii below.

To prove that these scales tend to zero, let $r>0$ be small enough that no other atom lies in $\overline B_r(x_0)$. Such radii exist because Lemma \ref{ch04:lem:atomic} yields only finitely many atoms. Exclude the at most countable radii for which $\nu(\partial B_r(x_0))>0$; the remaining continuity radii are still dense near zero. At every such radius, weak-* convergence of the critical measures and the absence of other atoms imply
\begin{equation}\label{ch04:eq:atomic-fixed-radius-limit}
F_k(r)\longrightarrow\nu(B_r(x_0)\cap\overline\Omega)=\nu_0 .
\end{equation}
Since $\tau<\nu_0$, eventually $F_k(r)>\tau$. The least radius satisfying \eqref{ch04:eq:atomic-selection-identity} must then obey $\sigma_k<r$. Because arbitrarily small continuity radii are available, this proves $\sigma_k\to0$.

The normalized mass and gradient identities are verified next. Put $x=x_0+\sigma_ky$. Then $dx=\sigma_k^ndy$, while the critical amplitude satisfies
\begin{equation}
\left(\sigma_k^{(n-2)/2}\right)^{2^*}
=\sigma_k^{(n-2)2^*/2}=\sigma_k^n .
\end{equation}
The two powers cancel under the change of variables, and hence
\begin{equation}
\begin{aligned}
\int_{\Omega_{0,k}\cap B_1(0)}|\widehat w_k|^{2^*}dy
&=\sigma_k^n\int_{\Omega_{0,k}\cap B_1(0)}
|w_k(x_0+\sigma_ky)|^{2^*}dy\\
&=\int_{\Omega\cap B_{\sigma_k}(x_0)}|w_k|^{2^*}dx
=F_k(\sigma_k)=\tau .
\end{aligned}
\end{equation}
This proves \eqref{ch04:eq:atomic-mass}. For the gradient, direct differentiation yields
\begin{equation}
\nabla\widehat w_k(y)
=\sigma_k^{n/2}(\nabla w_k)(x_0+\sigma_ky),
\qquad |\nabla\widehat w_k(y)|^2
=\sigma_k^n|(\nabla w_k)(x_0+\sigma_ky)|^2 .
\end{equation}
Using $dy=\sigma_k^{-n}dx$ and extending by zero yields
\begin{equation}
\int_{\chDR^n}|\nabla\widehat w_k|^2dy
=\int_\Omega|\nabla w_k|^2dx .
\end{equation}
The right-hand side is bounded because $u_k$ is bounded in $H_0^1(\Omega)$ and $w_k=u_k-u$ with a fixed weak limit $u$. This establishes \eqref{ch04:eq:atomic-gradient}.

In the original variable, the singular denominator becomes
\begin{equation}\label{ch04:eq:atomic-hardy-denominator}
|x_0+\sigma_ky|^2
=\sigma_k^2\left|a_{0,k}+y\right|^2,
\qquad a_{0,k}=\frac{x_0}{\sigma_k}.
\end{equation}
Thus the coefficient in the rescaled quadratic form is $\lambda/|a_{0,k}+y|^2$. If $x_0=0$, then $a_{0,k}=0$ and the coefficient is exactly $\lambda/|y|^2$. Because the origin belongs to the open domain $\Omega$, the number $d_0=\chDdist(0,\partial\Omega)$ is positive, and therefore
\begin{equation}
\frac{\chDdist(x_0,\partial\Omega)}{\sigma_k}
=\frac{d_0}{\sigma_k}\longrightarrow+\infty .
\end{equation}
This proves part (a).

Suppose now that $x_0\neq0$. Then $|a_{0,k}|=|x_0|/\sigma_k\to+\infty$. For any compact $K\subset\chDR^n$, choose $R_K$ such that $K\subset B_{R_K}(0)$. Once $|a_{0,k}|\geq2R_K$, the reverse triangle inequality yields
\begin{equation}
|a_{0,k}+y|\geq|a_{0,k}|-|y|
\geq|a_{0,k}|-R_K\geq\frac{|a_{0,k}|}{2}
\qquad(y\in K).
\end{equation}
It follows that
\begin{equation}\label{ch04:eq:atomic-hardy-vanishing}
\sup_{y\in K}\frac{\lambda}{|a_{0,k}+y|^2}
\leq\frac{4\lambda}{|a_{0,k}|^2}
=\frac{4\lambda\sigma_k^2}{|x_0|^2}\longrightarrow0 .
\end{equation}
If $x_0$ is an interior atom, put $d_0=\chDdist(x_0,\partial\Omega)>0$. Then
\begin{equation}
\frac{\chDdist(x_0,\partial\Omega)}{\sigma_k}
=\frac{d_0}{\sigma_k}\longrightarrow+\infty .
\end{equation}
Together with \eqref{ch04:eq:atomic-hardy-vanishing}, this proves part (b).

Finally, if $x_0\in\partial\Omega$, then $x_0\neq0$ because $0\in\Omega$. The coefficient assertion follows again from \eqref{ch04:eq:atomic-hardy-vanishing}, whereas
\begin{equation}
\frac{\chDdist(x_0,\partial\Omega)}{\sigma_k}=0
\qquad\text{for every }k .
\end{equation}
This proves part (c). Since an atom lies in $\overline\Omega$ and is either zero, a nonzero interior point, or a boundary point, the three alternatives are exhaustive and mutually exclusive.
\end{proof}

\begin{remark}\label{ch04:rem:atomic-scale-method}
The identity \eqref{ch04:eq:atomic-mass} fixes the scale using only the critical measure, while \eqref{ch04:eq:atomic-gradient} preserves the global Dirichlet bound. The normalized profiles therefore retain all finer-scale information inside the unit ball, and the same quadratic-form and critical-mass pairings remain available at the selected scale.
\end{remark}

\section{Localization conditions and explicit counterexamples}\label{ch04:sec:localization}
Far-field decay describes where mass is absent; the Palais--Smale condition also requires the local Euler--Lagrange pairing to vanish. The constructions below show that neither statement can replace the other.

\subsection{Interior Aubin--Talenti concentration}\label{ch04:subsec:interior-bubble}
A normalized Aubin--Talenti extremal \(\mathcal U\in D^{1,2}(\chDR^n)\) satisfies
\begin{equation*}
-\Delta\mathcal U=\mathcal U^{2^*-1},\qquad
\int_{\chDR^n}|\nabla\mathcal U|^2dy
=\int_{\chDR^n}\mathcal U^{2^*}dy=S_0^{n/2}.
\end{equation*}
Its explicit radial form and sharp Sobolev normalization are classical \citep{ch04:Talenti1976}. For \(\lambda=0\), extension by zero and dilations of compactly supported functions show that the domain constant \(S_0\) agrees with the sharp constant on \(\chDR^n\). Fix \(a\in\Omega\) and choose \(\rho>0\) such that \(B_{2\rho}(a)\subset\Omega\). Also fix \(\chi\in C_c^\infty(B_{2\rho}(a))\) satisfying \(0\leq\chi\leq1\) and \(\chi=1\) on \(B_\rho(a)\). Set
\begin{equation}\label{ch04:eq:truncated-bubble}
u_\varepsilon(x)=\chi(x)\,\varepsilon^{-(n-2)/2}
\mathcal U\left(\frac{x-a}{\varepsilon}\right).
\end{equation}
\begin{theorem}\label{ch04:thm:interior-bubble}
For \(\lambda=0\), the functions \eqref{ch04:eq:truncated-bubble} satisfy
\begin{equation}\label{ch04:eq:bubble-limits}
Q_0(u_\varepsilon)\to S_0^{n/2},\qquad
\|u_\varepsilon\|_{2^*}^{2^*}\to S_0^{n/2},\qquad
J_0(u_\varepsilon)\to c_0,
\qquad
\|J_0'(u_\varepsilon)\|_{H^{-1}}\to0.
\end{equation}
If \(y_0\in\partial\Omega\) and
\(0<\delta<\chDdist(a,\partial\Omega)-2\rho\), then
\begin{equation*}
\lim_{\varepsilon\to0}D_\delta(u_\varepsilon)=S_0^{n/2}>0.
\end{equation*}
\end{theorem}
\begin{proof}
The explicit normalization is
\begin{equation}
\mathcal U(y)=(n(n-2))^{(n-2)/4}(1+|y|^2)^{-(n-2)/2}.
\end{equation}
In particular, there is a dimensional constant \(C\) such that
\begin{equation}
0<\mathcal U(y)\leq C(1+|y|)^{2-n},
\qquad
|\nabla\mathcal U(y)|\leq C(1+|y|)^{1-n}.
\end{equation}
Thus \(|\nabla\mathcal U|^2\) and \(\mathcal U^{2^*}\) are integrable on \(\chDR^n\). Put
\begin{equation}
G_\varepsilon=\int_{|y|>\rho/\varepsilon}|\nabla\mathcal U|^2dy,
\qquad
N_\varepsilon=\int_{|y|>\rho/\varepsilon}\mathcal U^{2^*}dy .
\end{equation}
Dominated convergence, applied to the indicators of \(|y|>\rho/\varepsilon\), yields \(G_\varepsilon+N_\varepsilon\to0\). The pointwise decay also yields explicit error orders. Indeed, for \(R\geq1\), polar coordinates yield
\begin{equation}
\begin{aligned}
\int_{|y|>R}|\nabla\mathcal U|^2dy
&\leq C\int_R^\infty r^{n-1}(1+r)^{2-2n}dr
\leq C\int_R^\infty r^{1-n}dr
=CR^{2-n},\\
\int_{|y|>R}\mathcal U^{2^*}dy
&\leq C\int_R^\infty r^{n-1}(1+r)^{-2n}dr
\leq C\int_R^\infty r^{-n-1}dr
=CR^{-n}.
\end{aligned}
\end{equation}
Taking \(R=\rho/\varepsilon\) therefore yields
\begin{equation}\label{ch04:eq:bubble-tail-rates}
G_\varepsilon=O(\varepsilon^{n-2}),
\qquad
N_\varepsilon=O(\varepsilon^n),
\end{equation}
with constants depending on \(n\) and \(\rho\), but not on \(\varepsilon\).

The untruncated dilated profile is \(U_\varepsilon(x)=\varepsilon^{-(n-2)/2}\mathcal U((x-a)/\varepsilon)\). With \(x=a+\varepsilon y\), the critical exponents yield
\begin{equation}
\begin{aligned}
\int_{|x-a|>\rho}|\nabla U_\varepsilon(x)|^2dx
&=\int_{|y|>\rho/\varepsilon}|\nabla\mathcal U(y)|^2dy
=G_\varepsilon,\\
\int_{|x-a|>\rho}U_\varepsilon(x)^{2^*}dx
&=\int_{|y|>\rho/\varepsilon}\mathcal U(y)^{2^*}dy
=N_\varepsilon .
\end{aligned}
\end{equation}
The same change of variables on all of \(\chDR^n\) shows that the total gradient and critical masses remain equal to \(S_0^{n/2}\) for every \(\varepsilon\).

Differentiating the cutoff also produces a lower-order term:
\begin{equation}\label{ch04:eq:bubble-L2-scaling}
\int_{B_{2\rho}(a)}U_\varepsilon^2dx
=\varepsilon^2\int_{|y|<2\rho/\varepsilon}\mathcal U(y)^2dy .
\end{equation}
Using polar coordinates and the upper bound for \(\mathcal U\), we obtain
\begin{equation}
\int_{|y|<R}\mathcal U^2dy
\leq C\left(1+\int_1^Rr^{3-n}dr\right),
\qquad R\geq1 .
\end{equation}
Evaluating the radial integral in the three dimensional ranges yields
\begin{equation}
\int_{|y|<R}\mathcal U^2dy
\leq
\begin{cases}
C(1+R),&n=3,\\
C(1+\log R),&n=4,\\
C,&n\geq5.
\end{cases}
\end{equation}
Substitution of \(R=2\rho/\varepsilon\) into \eqref{ch04:eq:bubble-L2-scaling} therefore yields
\begin{equation}
L_\varepsilon:=\int_{B_{2\rho}(a)}U_\varepsilon^2dx
\leq
\begin{cases}
C(\varepsilon^2+\varepsilon),&n=3,\\
C\varepsilon^2(1+\log(1/\varepsilon)),&n=4,\\
C\varepsilon^2,&n\geq5,
\end{cases}
\end{equation}
and in every case \(L_\varepsilon\to0\).

The preceding bounds control \(u_\varepsilon=\chi U_\varepsilon\) as an approximation of \(U_\varepsilon\). Since \(\chi=1\) on \(B_\rho(a)\), the product rule and the elementary inequality \(|X+Y|^2\leq2|X|^2+2|Y|^2\) yield
\begin{equation}
\begin{aligned}
\|\nabla(u_\varepsilon-U_\varepsilon)\|_2^2
&=\int_\Omega |(\chi-1)\nabla U_\varepsilon
+U_\varepsilon\nabla\chi|^2dx\\
&\leq 2\|\chi-1\|_\infty^2G_\varepsilon
+2\|\nabla\chi\|_\infty^2L_\varepsilon .
\end{aligned}
\end{equation}
Consequently, the error \(\eta_\varepsilon:=\|\nabla(u_\varepsilon-U_\varepsilon)\|_2\) tends to zero. The triangle inequality and the scale invariance of \(\|\nabla U_\varepsilon\|_2\) then yield
\begin{equation}
\left|Q_0(u_\varepsilon)^{1/2}-S_0^{n/4}\right|
=\left|\|\nabla u_\varepsilon\|_2-\|\nabla U_\varepsilon\|_2\right|
\leq\eta_\varepsilon\longrightarrow0,
\end{equation}
which proves the first limit in \eqref{ch04:eq:bubble-limits}. For the critical mass, the inequalities \(0\leq\chi\leq1\) and \(\chi=1\) inside \(B_\rho(a)\) imply
\begin{equation}
\left|\int_\Omega u_\varepsilon^{2^*}dx
-\int_{\chDR^n}U_\varepsilon^{2^*}dx\right|
\leq\int_{|x-a|>\rho}(1-\chi^{2^*})U_\varepsilon^{2^*}dx
\leq N_\varepsilon .
\end{equation}
Here the integral over \(\chDR^n\setminus\Omega\) of \(U_\varepsilon^{2^*}\) is also contained in the exterior tail. Hence \(\|u_\varepsilon\|_{2^*}^{2^*}\to S_0^{n/2}\). Finally, the energy satisfies
\begin{equation}
\begin{aligned}
J_0(u_\varepsilon)
&=\frac12Q_0(u_\varepsilon)-\frac1{2^*}\|u_\varepsilon\|_{2^*}^{2^*}\\
&\longrightarrow\left(\frac12-\frac1{2^*}\right)S_0^{n/2}
=\frac1nS_0^{n/2}=c_0 .
\end{aligned}
\end{equation}

To estimate the derivative, expand the Laplacian of the product and use \(-\Delta U_\varepsilon=U_\varepsilon^{2^*-1}\). This yields the exact residual
\begin{equation}
\begin{aligned}
R_\varepsilon
&:=-\Delta u_\varepsilon-u_\varepsilon^{2^*-1}\\
&=(\chi-\chi^{2^*-1})U_\varepsilon^{2^*-1}
-2\nabla\chi\cdot\nabla U_\varepsilon-U_\varepsilon\Delta\chi .
\end{aligned}
\end{equation}
All three terms vanish outside the fixed annulus
\begin{equation}
A_\rho=\{x:\rho\leq|x-a|\leq2\rho\}.
\end{equation}
The three terms are estimated according to the duality \(\langle R_\varepsilon,\varphi\rangle\leq\|R_\varepsilon\|_{H^{-1}}\|\nabla\varphi\|_2\).

Set \(r=2^*/(2^*-1)\), the conjugate exponent to \(2^*\). For the first term, boundedness of \(\chi-\chi^{2^*-1}\) and \(r(2^*-1)=2^*\) yield
\begin{equation}
\left\|(\chi-\chi^{2^*-1})U_\varepsilon^{2^*-1}\right\|_r
\leq C\left(\int_{A_\rho}U_\varepsilon^{2^*}dx\right)^{1/r}
\leq CN_\varepsilon^{1/r}.
\end{equation}
For every \(\varphi\in H_0^1(\Omega)\), H\"older's inequality and Sobolev's inequality therefore yield
\begin{equation}
\left|\int_\Omega(\chi-\chi^{2^*-1})U_\varepsilon^{2^*-1}\varphi\,dx\right|
\leq CN_\varepsilon^{1/r}\|\varphi\|_{2^*}
\leq CN_\varepsilon^{1/r}\|\nabla\varphi\|_2 .
\end{equation}
For the second and third terms, the bounded-domain embedding \(H_0^1(\Omega)\hookrightarrow L^2(\Omega)\) yields
\begin{equation}
\left|\int_\Omega(-2\nabla\chi\cdot\nabla U_\varepsilon)\varphi\,dx\right|
\leq C\|\nabla\chi\|_\infty G_\varepsilon^{1/2}
\|\nabla\varphi\|_2
\end{equation}
and
\begin{equation}
\left|\int_\Omega U_\varepsilon\Delta\chi\,\varphi\,dx\right|
\leq C\|\Delta\chi\|_\infty L_\varepsilon^{1/2}
\|\nabla\varphi\|_2 .
\end{equation}
Taking the supremum over \(\|\nabla\varphi\|_2\leq1\) and adding the three estimates proves
\begin{equation}
\|J_0'(u_\varepsilon)\|_{H^{-1}}
=\|R_\varepsilon\|_{H^{-1}}
\leq C\left(N_\varepsilon^{1/r}+G_\varepsilon^{1/2}+L_\varepsilon^{1/2}\right)
\longrightarrow0 .
\end{equation}
This completes the proof of \eqref{ch04:eq:bubble-limits}.

For the final assertion, every \(x\in\supp u_\varepsilon\subset B_{2\rho}(a)\) satisfies
\begin{equation}
|x-y_0|\geq |a-y_0|-|x-a|
\geq\chDdist(a,\partial\Omega)-2\rho>\delta .
\end{equation}
The whole support therefore lies in \(\Omega\setminus B_\delta(y_0)\). It follows that \(D_\delta(u_\varepsilon)=Q_0(u_\varepsilon)\) for every \(\varepsilon\), and the first limit in \eqref{ch04:eq:bubble-limits} yields the claimed value \(S_0^{n/2}\).
\end{proof}
\begin{remark}\label{ch04:rem:interior-bubble-localization}
The positive limit of \(D_\delta\) coexists with the asymptotic Palais--Smale condition because the fixed far-field is measured from the boundary point \(y_0\), whereas the bubble is supported near the interior point \(a\).
\end{remark}

\subsection{Critical concentration without an asymptotic equation}\label{ch04:subsec:non-ps-collapse}
A second construction retains every far-field decay condition while keeping a fixed nonzero local pairing.
\begin{theorem}\label{ch04:thm:non-ps-collapse}
Let \(w\in C_c^\infty(\chDR^n)\setminus\{0\}\) satisfy
\begin{equation*}
A:=\int_{\chDR^n}|\nabla w|^2dy\neq
B:=\int_{\chDR^n}|w|^{2^*}dy.
\end{equation*}
Given \(y_0\in\partial\Omega\), there are \(z_k\in\Omega\) and \(\sigma_k>0\) such that \(z_k\to y_0\) and \(\sigma_k/\chDdist(z_k,\partial\Omega)\to0\); moreover, the functions
\begin{equation*}
v_k(x)=\sigma_k^{-(n-2)/2}w\left(\frac{x-z_k}{\sigma_k}\right)
\end{equation*}
belong to \(H_0^1(\Omega)\), have uniformly bounded energy, and satisfy
\begin{equation*}
D_\delta(v_k)=H_\delta(v_k)=0
\quad\text{for every fixed }\delta>0\text{ and all large }k,
\end{equation*}
whereas
\begin{equation}\label{ch04:eq:derivative-gap}
\liminf_{k\to\infty}\|J_0'(v_k)\|_{H^{-1}}
\geq \frac{|A-B|}{A^{1/2}}>0.
\end{equation}
\end{theorem}
\begin{proof}
Because \(\Omega\) has a \(C^2\) boundary, let \(\nu\) denote the inward unit normal at \(y_0\). The inward normal line lies in a tubular neighborhood of the boundary for small positive displacement. There is therefore \(t_0>0\) such that, for every \(0<t<t_0\),
\begin{equation}
z(t):=y_0+t\nu\in\Omega,
\qquad \chDdist(z(t),\partial\Omega)=t,
\qquad B_t(z(t))\subset\Omega .
\end{equation}
Choose \(t_k\downarrow0\) with \(t_k<t_0\), and set \(z_k=z(t_k)\) and \(\sigma_k=t_k^2\). Then \(z_k\to y_0\) and
\begin{equation}
\frac{\sigma_k}{\chDdist(z_k,\partial\Omega)}
=\frac{t_k^2}{t_k}=t_k\longrightarrow0 .
\end{equation}

Let \(R>0\) be such that \(\supp w\subset B_R(0)\). The definition of \(v_k\) shows that \(w((x-z_k)/\sigma_k)=0\) unless \(|x-z_k|<\sigma_kR\). Hence
\begin{equation}
\supp v_k\subset \overline{B_{\sigma_kR}(z_k)}.
\end{equation}
For all sufficiently large \(k\), we have \(\sigma_kR=t_k^2R<t_k\), and the support is contained in \(B_{t_k}(z_k)\subset\Omega\). In particular, the function \(v_k\) is smooth and compactly supported in \(\Omega\), and therefore belongs to \(H_0^1(\Omega)\).

The far-field integrals vanish identically for all sufficiently large indices. Fix \(\delta>0\). If \(x\) belongs to the support of \(v_k\), then
\begin{equation}
|x-y_0|\leq|x-z_k|+|z_k-y_0|
\leq\sigma_kR+t_k=t_k^2R+t_k .
\end{equation}
The right-hand side tends to zero. Thus, for all sufficiently large \(k\) depending on the fixed \(\delta\), the support is contained in \(B_\delta(y_0)\). Both \(D_\delta\) and \(H_\delta\) integrate only over the complement of that ball, where \(v_k\) and its gradient vanish identically. Consequently, both far-field quantities satisfy
\begin{equation}
D_\delta(v_k)=H_\delta(v_k)=0
\end{equation}
for those \(k\).

For the scale-invariant masses, set \(x=z_k+\sigma_ky\). Then \(dx=\sigma_k^n dy\) and
\begin{equation}
\nabla v_k(x)=\sigma_k^{-n/2}\nabla w(y).
\end{equation}
Therefore
\begin{equation}
\begin{aligned}
\|\nabla v_k\|_2^2
&=\sigma_k^{-n}\sigma_k^n\int_{\chDR^n}|\nabla w|^2dy=A,\\
\|v_k\|_{2^*}^{2^*}
&=\sigma_k^{-(n-2)2^*/2}\sigma_k^n
\int_{\chDR^n}|w|^{2^*}dy=B,
\end{aligned}
\end{equation}
where \((n-2)2^*/2=n\). In particular, the energy satisfies
\begin{equation}
J_0(v_k)=\frac A2-\frac B{2^*}
\end{equation}
is independent of \(k\), proving uniform boundedness of the energy and of the Dirichlet norms.

Finally, the function \(v_k\) itself is an admissible test function. Its Dirichlet norm is \(A^{1/2}>0\), and
\begin{equation}
\begin{aligned}
\langle J_0'(v_k),v_k\rangle
&=\int_\Omega|\nabla v_k|^2dx
-\int_\Omega|v_k|^{2^*}dx\\
&=A-B .
\end{aligned}
\end{equation}
Using \(\varphi=\pm v_k/A^{1/2}\), with the sign chosen according to \(A-B\), in the definition of the dual norm yields
\begin{equation}
\|J_0'(v_k)\|_{H^{-1}}
\geq\frac{|A-B|}{A^{1/2}}
\qquad\text{for every }k .
\end{equation}
The right-hand side is a strictly positive constant by hypothesis. Taking \(\liminf\) proves \eqref{ch04:eq:derivative-gap}, while the preceding support calculation proves all the far-field assertions.
\end{proof}

\begin{remark}\label{ch04:rem:amplitude-choice}
Any nonzero \(w\) can be used after replacing it by \(2w\) if necessary: equality \(A=B\) would otherwise become \(4A=2^{2^*}B\), which is impossible because \(2^*>2\).
\end{remark}

\subsection{The critical far-field mass supplied by the two conditions}\label{ch04:subsec:far-field}
The two conditions control the remaining critical norm through a cutoff and the Sobolev inequality.
\begin{theorem}\label{ch04:prop:far-field}
Let \(y_0\in\partial\Omega\), and let \(\{v_k\}\subset H_0^1(\Omega)\) be bounded. Assume that for every fixed \(\delta>0\) the following far-field condition holds:
\begin{equation*}
D_\delta(v_k)+H_\delta(v_k)\longrightarrow0.
\end{equation*}
Then, for every fixed \(\delta>0\), the critical mass also satisfies
\begin{equation}\label{ch04:eq:far-critical}
\int_{\Omega\setminus B_\delta(y_0)}|v_k|^{2^*}dx\longrightarrow0.
\end{equation}
\end{theorem}
\begin{proof}
Fix \(\delta>0\). Choose a radial cutoff \(\psi_\delta\in C^\infty(\chDR^n)\) such that
\begin{equation}
0\leq\psi_\delta\leq1,
\qquad
\psi_\delta=0\ \text{on }B_{\delta/2}(y_0),
\qquad
\psi_\delta=1\ \text{outside }B_\delta(y_0),
\qquad
|\nabla\psi_\delta|\leq\frac{C}{\delta}.
\end{equation}
For instance, one may take a smooth nondecreasing function of \(|x-y_0|/\delta\) that changes from zero to one on the interval \([1/2,1]\). Multiplication by \(\psi_\delta\) preserves \(H_0^1(\Omega)\), and zero extension yields \(\psi_\delta v_k\in D^{1,2}(\chDR^n)\).

The sharp Sobolev inequality, with its constant absorbed into \(C=C(n)\), yields
\begin{equation}\label{ch04:eq:far-field-sobolev-step}
\begin{aligned}
\int_{\Omega\setminus B_\delta(y_0)}|v_k|^{2^*}dx
&\leq\int_\Omega|\psi_\delta v_k|^{2^*}dx\\
&\leq C\left(\int_\Omega|\nabla(\psi_\delta v_k)|^2dx\right)^{2^*/2}.
\end{aligned}
\end{equation}
The first inequality uses \(\psi_\delta=1\) on the desired region and \(0\leq\psi_\delta\leq1\) elsewhere.

The Dirichlet norm on the right is estimated using the product rule, which yields
\begin{equation}
\nabla(\psi_\delta v_k)
=\psi_\delta\nabla v_k+v_k\nabla\psi_\delta .
\end{equation}
Since both \(\psi_\delta\) and \(\nabla\psi_\delta\) vanish on \(B_{\delta/2}(y_0)\), expansion of the square yields
\begin{equation}\label{ch04:eq:far-field-gradient-step}
\begin{aligned}
\int_\Omega|\nabla(\psi_\delta v_k)|^2dx
&\leq2\int_\Omega\psi_\delta^2|\nabla v_k|^2dx
+2\int_\Omega v_k^2|\nabla\psi_\delta|^2dx\\
&\leq2D_{\delta/2}(v_k)
+\frac{C}{\delta^2}
\int_{\Omega\setminus B_{\delta/2}(y_0)}v_k^2dx .
\end{aligned}
\end{equation}
To control the unweighted \(L^2\)-integral by the Hardy integral, put \(L=\operatorname{diam}(\Omega)\). Because \(0\in\Omega\), every \(x\in\Omega\) satisfies \(|x|\leq L\), and hence \(v_k^2\leq L^2v_k^2/|x|^2\) almost everywhere. It follows that
\begin{equation}\label{ch04:eq:far-field-hardy-step}
\int_{\Omega\setminus B_{\delta/2}(y_0)}v_k^2dx
\leq L^2\int_{\Omega\setminus B_{\delta/2}(y_0)}
\frac{v_k^2}{|x|^2}dx
=L^2H_{\delta/2}(v_k).
\end{equation}
Combining \eqref{ch04:eq:far-field-gradient-step} and \eqref{ch04:eq:far-field-hardy-step} yields
\begin{equation}
G_k:=\int_\Omega|\nabla(\psi_\delta v_k)|^2dx
\leq2D_{\delta/2}(v_k)
+\frac{CL^2}{\delta^2}H_{\delta/2}(v_k).
\end{equation}
The hypothesis applied at the fixed radius \(\delta/2\) therefore yields \(G_k\to0\). Returning to \eqref{ch04:eq:far-field-sobolev-step}, we obtain
\begin{equation}
0\leq\int_{\Omega\setminus B_\delta(y_0)}|v_k|^{2^*}dx
\leq CG_k^{2^*/2}\longrightarrow0,
\end{equation}
because \(2^*/2>0\). Since \(\delta>0\) was arbitrary, this is exactly \eqref{ch04:eq:far-critical}.
\end{proof}

\begin{remark}\label{ch04:subsec:comparison}
Han's theorem concerns positive nearly critical solutions and connects their concentration to Green's function \citep{ch04:Han1991}; Druet's three-dimensional equivalence concerns coercive lower-order minimization problems and the diagonal regular part of that Green function \citep{ch04:Druet2002}. The multibubble analysis of K\"onig--Laurain retains positivity, dimension three, a perturbation parameter, and Dirichlet boundary conditions in its Green--Robin matrix formulation \citep{ch04:KonigLaurain2025}. These mechanisms provide refined profile information beyond the measure-level normalization in Theorem \ref{ch04:thm:atomic-scale}.

Quantitative stability introduces a different quantity. The Sobolev deficit controls a distance to Talenti extremals in \citep{ch04:CianchiFuscoMaggiPratelli2009}, and sharp gradient stability identifies the optimal powers in \citep{ch04:FigalliZhang2022}. For sums of bubbles, the dimensional corrections in \citep{ch04:DengSunWei2025} quantify interactions absent from measure atoms. The Yamabe sequences in \citep{ch04:Brendle2008,ch04:BrendleMarques2009} and the radial Neumann dichotomy in \citep{ch04:BonheureCasterasPremoselli2024} show the dependence of compactness on the equation, dimension, positivity, symmetry, and boundary conditions. A Hardy quantitative estimate therefore requires extremal geometry and interaction bookkeeping adapted to the Hardy term.

\end{remark}

\chapter[A Double-Layer Cutoff Weighted Integral Method]{A Double-Layer Cutoff Weighted Integral Method: Tail Criteria for Stable Bernstein Rigidity}
\label{chap:double-layer-method}
\setcounter{hypothesis}{0}
 
\vspace{0.8em}
\begin{paperabstract}
In this paper, we prove flatness of complete two-sided stable minimal immersions under explicit cutoff-energy and weighted tail hypotheses. A continuous two-transition cutoff is constructed with joining values $1,\frac12,0$ and disjoint inner and outer gradient bands. Stability, Simons' identity, and the improved Kato inequality yield the unweighted estimate
\begin{equation*}
\int_M\Psi^2|A|^4\le\left(\frac n2+\sqrt{2n}-\sqrt{\frac2n}\right)\int_M|A|^2|\nabla\Psi|^2.
\end{equation*}
Consequently, a vanishing cutoff-energy criterion implies flatness. A sharp annular-energy criterion strengthens the usual subquadratic ball-growth condition. Further geometric applications include volume-growth hypotheses combined with $L^p$ curvature moments, mixed endpoint moments, or explicit pointwise curvature decay; the critical volume exponents are included. For a positive superharmonic weight $w$, an exact Green identity reduces weighted rigidity to two explicit tail conditions involving the cutoff energy and the two Green errors. A separate radial example proves that the two gradient estimates alone do not force cutoff energy to vanish. We also derive the volume--shell integral relation, an ambient-distance superharmonicity calculation, a weighted Sobolev approximation criterion, the constant-mode Hardy estimate for the Simons cone, and a local weighted Michael--Simon inequality.

\vskip2mm
\noindent\textbf{Keywords:} Stable minimal hypersurfaces; double-layer cutoff; Simons identity; improved Kato inequality; weighted integral; tail rigidity
\noindent{\small \textbf{2020 Mathematics Subject Classification:} 53C42, 49Q05, 53A10\par}
\end{paperabstract}

\section{Introduction}
\label{ch05:sec:intro}
\subsection{Research Background}

We recall that Bernstein's theorem for entire minimal graphs was completed through the work of Fleming, De Giorgi, Almgren, Simons, and Bombieri--De Giorgi--Giusti \cite{ch08:Fleming1962,ch07:DeGiorgi1965,ch08:Almgren1966,ch08:Simons1968,ch08:BombieriDeGiorgiGiusti1969}. Entire minimal graphs in $\mathbb R^{n+1}$ are flat for $n\le7$, whereas nonflat examples exist for $n\ge8$. Simons' identity and the stability of the cone over $\mathbb S^3(1/\sqrt2)\times\mathbb S^3(1/\sqrt2)$ are central to the dimensional analysis. The minimizing property of this cone is proved in \cite[Theorem A]{ch08:BombieriDeGiorgiGiusti1969}; calibration theory supplies a broader framework for the distinction between minimizing and merely stationary cones \cite{ch05:HarveyLawson1982}.

We recall that stability replaces the graph condition by the second-variation inequality
\begin{equation*}
\int_M|A|^2\varphi^2\le\int_M|\nabla\varphi|^2,
\qquad \varphi\in C_c^\infty(M).
\end{equation*}
Complete two-sided stable minimal surfaces in $\mathbb R^3$ are planes by do Carmo--Peng, Fischer-Colbrie--Schoen, and Pogorelov \cite[Theorem 1.2]{ch07:dCP1979}, \cite[Corollary 4]{ch07:FischerColbrieSchoen1980}, \cite{ch05:Pog1981}. Pogorelov's simply connected formulation yields the two-sided conclusion after passing to the universal cover. Schoen--Simon--Yau established curvature estimates under Euclidean volume growth in intrinsic dimensions at most five \cite{ch08:SchoenSimonYau1975}. Schoen--Simon established the corresponding embedded dimension-six regularity theory \cite{ch05:SchoenSimon1981}. Bellettini extended the Bernstein-type conclusion to two-sided stable minimal immersions in intrinsic dimensions at most six under properness, or completeness, together with Euclidean mass growth \cite[Theorem 1 and Remark 1.2]{ch10:Bellettini2025}. The 1975 curvature estimates and the later dimension-six regularity theorem are therefore separate results with different hypotheses.

We now recall the unconditional higher-dimensional results, which use additional geometric and analytic mechanisms. Chodosh--Li solved the $\mathbb R^4$ case using Green-function level sets and, in another approach, warped $\mu$-bubbles \cite{ch10:ChodoshLi2024,ch05:ChodoshLi2023}. In the Green-function approach, integration over level sets and a refinement of Munteanu--Wang's monotonicity formula provide the principal analytic controls \cite[Sections 2.1 and 4]{ch10:ChodoshLi2024}. Chodosh--Li--Minter--Stryker treated $\mathbb R^5$ using spectral bi-Ricci techniques \cite{ch10:ChodoshLiMinterStryker2024}, and Mazet treated $\mathbb R^6$ using the corresponding spectral volume comparison \cite{ch05:Mazet2025}. Hong--Li--Wang proved the stable Bernstein theorem for complete two-sided stable minimal immersions in $\mathbb R^7$ \cite[Theorem 1.1]{ch05:HongLiWang2026}. Related $\mu$-bubble and spectral methods appear in positive scalar curvature geometry \cite{ch05:ChodoshLiSoap2024,ch06:ChodoshLiStrykerJEMS2026}. These methods provide volume or moment estimates external to the elementary cutoff calculation; they are not consequences of choosing a slowly decaying cutoff.

A complementary Green-function mechanism is used in this paper. Cabr\'e--Catino--Mari--Mastrolia--Roncoroni derived Green-kernel gradient estimates under spectral Ricci bounds and used them to obtain another proof in $\mathbb R^4$ \cite{ch05:CabreGreen2026}. Hong--Wang developed mixed radial volume comparison under spectral Ricci bounds and obtained polynomial weighted volume growth. They combined this volume estimate with the weighted $L^4$ curvature inequality of Cabr\'e--Catino--Mari--Mastrolia--Roncoroni to obtain another proof in $\mathbb R^4$ \cite{ch05:HongWangMixed2026,ch05:CabreGreen2026}. These arguments supply specific analytic inputs rather than an interchangeable formal weight. In the six-dimensional critical case, we distinguish two energies $E_1=\int|A|^2|\nabla G|^2G^{-3/2}dV_g$ and $E_2=\int|A|^4G^{1/2}dV_g$, together with a coercive integral identity and a nonpositive boundary sign. These quantities are combined into an explicit Green-closure hypothesis; the double-layer construction starts only after that hypothesis has been stated.

The analytic comparison is equally important. Michael--Simon yields an unweighted Sobolev inequality for compactly supported functions \cite[Theorem 2.1]{ch08:MichaelSimon1973}, while monotonicity controls mass ratios only under suitable mass hypotheses \cite[Section 5.1]{ch08:Allard1972}. Hardt--Simon constructs smooth minimizing hypersurfaces asymptotic to minimizing cones with isolated singularities \cite[Theorem~2.1]{ch05:HardtSimon1985}. Edelen--Spolaor and Colombo--Edelen--Spolaor show the detailed geometric hypotheses needed for regularity near quadratic and polyhedral cones \cite{ch07:EdelenSpolaor2023,ch07:ColomboEdelenSpolaor2022}. Multiscale excess and center-manifold techniques in higher codimension similarly require specific variational inputs \cite{ch10:DLSGradient2014,ch10:DLSCenter2016}. For properly embedded minimal surfaces, completeness, properness, and global topology play distinct roles \cite{ch05:ColdingMinicozzi2008CY,ch05:MeeksRosenberg2005}.

The structural side of the problem is equally relevant. For $n\ge3$, Cao--Shen--Zhu proved that a complete noncompact oriented stable minimal hypersurface in $\mathbb R^{n+1}$ has only one end \cite[Theorem 1]{ch05:CaoShenZhu1997}, while Shen--Ye introduced bi-Ricci curvature as a mechanism for analyzing stable minimal surfaces in curved ambient manifolds \cite{ch05:ShenYe1996}. Gromov's work on positive curvature and spectral gaps supplies the broader scalar-curvature framework \cite{ch05:Gromov1993}, and Zhu's width estimate and doubly warped product illustrate the geometric consequences of such spectral and curvature hypotheses \cite{ch05:Zhu2021}. Bray's thesis provides an early connection between minimal-surface methods and scalar-curvature volume comparison \cite{ch05:Bray1997}. Antonelli--Xu's spectral Bishop--Gromov comparison is the precise volume input used in Mazet's approach \cite{ch05:AntonelliXu2024,ch05:Mazet2025}. Brendle's sharp isoperimetric inequality supplies a different but related way to control mass and volume growth \cite{ch07:Brendle2021}.

Minimal-hypersurface methods also connect with scalar-curvature and mass problems through weak inverse mean curvature flow and conformal flow \cite{ch05:HuiskenIlmanen2001,ch05:Bray2001,ch05:BrayLee2009}, isoperimetric-profile techniques \cite{ch05:Bray1997}, graph identities \cite[Theorem 6 and Corollary 7]{ch05:Lam2011}, and $p$-capacitary potentials \cite[Theorems 1.1 and 2.2]{ch05:AgostinianiPenrose2022}. Monotonicity formulas for harmonic and capacitary potentials supply the potential-theoretic counterpart of these arguments \cite{ch05:AgostinianiMazzieri2020}, and a proof of the positive mass theorem based directly on the Green function was given by Agostiniani--Mazzieri--Oronzio \cite{ch05:AgostinianiMazzieriOronzio2024}. The classical differential-geometric background is documented in \cite{ch05:Osserman1986,ch05:MeeksPerez2011,ch05:ColdingMinicozzi2011,ch05:Giusti1984}; stable-surface estimates and subsequent curvature and Bernstein results appear in \cite{ch06:Schoen1984,ch05:Simon1976,ch05:Simon1977}.

Parametric and anisotropic theories provide useful contrasts. Stationary-curvature and parametric existence results appear in \cite[Theorems 1 and 3]{ch05:White1987} and \cite[Theorem 3.4]{ch05:White1991}, respectively, while $F$-stable pointwise estimates and stable anisotropic Bernstein results require explicit integrand-closeness hypotheses \cite{ch05:Winklmann2005,ch05:LiXia2025}; related regularity and Bernstein conclusions for $\delta$-stable minimal hypersurfaces also require precise threshold hypotheses \cite{ch05:HongLiWang2024}. Entire solutions and the anisotropic Bernstein phenomenon are treated in \cite{ch05:Mooney2022,ch05:MooneyYang2023}, and a conformal proof in $\mathbb R^4$ appears in \cite{ch10:CatinoMastroliaRoncoroni2024}. These distinct mechanisms reinforce the need to preserve exact variational assumptions.

The development of weighted integral estimates for stable minimal hypersurfaces in \cite{zeng:ch06} provides a series-level counterpart to the present study of double-layer cutoff energy and stable Bernstein rigidity. Its role here is to clarify the application background and the division of analytic tasks. Related external foundations include \cite{ch08:SchoenSimonYau1975,ch08:Simons1968}, which supply the variational, geometric, or measure-theoretic inputs used in the subsequent arguments. In this setting, the present chapter uses two cutoff scales to convert weighted tail bounds into rigidity while preserving the independent roles of concentration and cone defects.

\subsection{Motivation and Challenges}

Our starting point is a direct stability test with $\Psi|A|$ and an integration of Simons' identity, which produce three curvature quantities:
\begin{equation*}
Q_\Psi=\int_M\Psi^2|A|^4,\qquad
G_\Psi=\int_M\Psi^2|\nabla A|^2,\qquad
D_\Psi=\int_M|A|^2|\nabla\Psi|^2.
\end{equation*}
The essential issue is whether $D_\Psi$ and the remaining Green terms tend to zero. A radial weight cannot be inserted into an already integrated scalar inequality. It must be placed in the test function before differentiation, and the square-root weight produces additional gradient terms.

A second issue is the geometry of the distance function. Intrinsic distance need not be smooth on the cut locus, and its Laplacian does not satisfy the same identity as ambient Euclidean distance on a minimal immersion. We therefore use Lipschitz stability tests and prove superharmonicity only for the explicitly identified ambient radial weight.

Third, a nested product of an inner cutoff and an outer cutoff can destroy the outer transition: if the inner factor vanishes before the outer one begins, their product is just the inner cutoff. The present construction uses two adjacent transition bands with values $1,\frac12,0$. Its inner and outer gradients have disjoint supports and scales $R^{-1}$ and $R^{-\gamma}$.

Finally, a finite upper bound for the volume function does not imply the same bound for its derivative on every radius. Likewise, the formula $\int_Y|\nabla\psi|^2\ge\lambda_1\int_Y\psi^2$ requires zero mean. These are the two places where integral and spectral decompositions are indispensable.

\subsection{Main Results}

Our main conclusions are geometric rigidity theorems for stable minimal immersions under explicit integral tail hypotheses.

\begin{theorem}
\label{ch05:theorem:vanishing_cutoff_energy_rigidity}
Let $M^n\looparrowright\mathbb R^{n+1}$, $n\ge2$, be a connected complete two-sided stable minimal immersion, and let $\Psi$ be compactly supported Lipschitz. Then
\begin{equation*}
Q_\Psi\le\left(\frac n2+\sqrt{2n}-\sqrt{\frac2n}\right)D_\Psi .
\end{equation*}
Moreover, if $(\Psi_R)$ is a sequence of compactly supported Lipschitz functions such that $\Psi_R\to1$ pointwise and $D_{\Psi_R}\to0$, then $A\equiv0$, and the image of $M$ is an affine hyperplane.
\end{theorem}
\begin{remarkstar}
Compared with weighted integral estimates for stable minimal hypersurfaces \cite{zeng:ch06}, the present chapter uses two cutoff scales to convert weighted tail bounds into rigidity while preserving the independent roles of concentration and cone defects. The comparison separates the roles of the two constructions rather than identifying their constants or hypotheses.
\end{remarkstar}

\begin{remark}
The displayed constant is explicit. The result applies to every compactly supported Lipschitz test and includes the geometric flatness conclusion. The proof is given in Section \ref{ch05:sec:stable_bernstein_rigidity}.
\end{remark}

\begin{theorem}
\label{ch05:corollary:finite_energy_rigidity}
Let $M^n\looparrowright\mathbb R^{n+1}$, $n\ge2$, be a connected complete two-sided stable minimal immersion. If $\int_M|A|^2<\infty$ and $\Psi_R$ is the two-transition family, then $D_{\Psi_R}\to0$, and the image of $M$ is an affine hyperplane. Moreover, under the same finite-energy hypothesis alone, $\int_M\Psi_R\langle\nabla\Psi_R,\nabla|A|^2\rangle\,dV_g\to0$.
\end{theorem}

\begin{remark}
The finite-energy statement uses only $\int_M|A|^2<\infty$, including the Green-tail assertion, whose rate is estimated in Proposition \ref{ch05:prop:finite_energy_green_tail_rate}. The quadratic-growth theorem below permits infinite total energy, while the weighted tail theorem permits nonconstant positive superharmonic weights. These conclusions address different mechanisms for controlling the cutoff and Green errors.
\end{remark}

\begin{theorem}
\label{ch05:theorem:quadratic_energy_growth_rigidity}
Let $M^n\looparrowright\mathbb R^{n+1}$, $n\ge2$, be a connected complete two-sided stable minimal immersion. If
\begin{equation*}
\liminf_{R\to\infty}R^{-2}
\int_{B_R\setminus B_{R/2}}|A|^2\,dV_g=0,
\end{equation*}
then $A\equiv0$, and the image of $M$ is an affine hyperplane.
\end{theorem}
\begin{remarkstar}
The framework of scale-normalized curvature defects for isolated conical singularities \cite{zeng:ch07} complements double-layer cutoff energy and stable Bernstein rigidity: the former supplies its own geometric or variational input, while the present argument uses that input only at the level of background and method comparison.
\end{remarkstar}

\begin{remark}
The annular hypothesis is weaker than subquadratic growth of the whole ball energy and permits infinite total energy. Finite global energy also implies it. The proof is given in Section \ref{ch05:sec:stable_bernstein_rigidity}.
\end{remark}

\begin{theorem}
\label{ch05:theorem:moment_volume_rigidity}
Let $M^n\looparrowright\mathbb R^{n+1}$, $n\ge2$, be a connected complete two-sided stable minimal immersion. Suppose that $|A|\in L^p(M)$ for some $p>2$ and that there are $0<q\le2p/(p-2)$ and a sequence $R_j\to\infty$ such that
\begin{equation*}
\operatorname{Vol}(B_{R_j})\le C_0R_j^q.
\end{equation*}
Then $A\equiv0$, and the image of $M$ is an affine hyperplane. In particular, $|A|\in L^4(M)$ and $q\le4$ suffice. The same proof applies whenever the volume sequence satisfies $R_j^{q(1-2/p)-2}\tau_p(R_j/2)^2\to0$, where $\tau_p(R)=\||A|\|_{L^p(\{d>R\})}$.
\end{theorem}

\begin{theorem}
\label{ch05:corollary:mixed_moment_volume_rigidity}
Under the same geometric assumptions on $M$, suppose that
\begin{equation*}
|A|\in L^{n/(n-1)}(M)\cap L^4(M) .
\end{equation*}
Then $M$ is flat; no volume-growth hypothesis is needed. The same conclusion also follows whenever a volume bound $\operatorname{Vol}(B_{R_j})\le C_0R_j^q$ along a sequence with $0<q\le2n$ is additionally available, in particular under Euclidean volume growth along a sequence.
\end{theorem}

\begin{theorem}
\label{ch05:corollary:pointwise_decay_volume_rigidity}
Under the same geometric assumptions on $M$, suppose that $\operatorname{Vol}(B_{R_j})\le C_0R_j^q$ along a sequence $R_j\to\infty$ and $|A|(p)\le C(1+d(p))^{-\alpha}$ with $\alpha>(q-2)/(2+2\sqrt{2/n})$. Then $M$ is flat. The conclusion also holds at $\alpha=(q-2)/2$ if $|A|(p)=o(d(p)^{-\alpha})$; under Euclidean volume growth along a sequence, this critical condition reads $|A|(p)=o(d(p)^{-(n-2)/2})$. At the endpoint $\alpha_*=(q-2)/(2+2\sqrt{2/n})$, flatness follows in either of the quantitative forms of Corollary \ref{ch05:corr:power_family_rigidity}(4).
\end{theorem}

\begin{remark}
Since minimality and the Gauss equation give $R_g=-|A|^2$, these results may equivalently be phrased in terms of intrinsic scalar curvature. For example, $R_g\in L^r(M)$, $r>1$, together with $\operatorname{Vol}(B_{R_j})\le C_0R_j^q$ along a sequence and $q\le2r/(r-1)$ suffices; finite $\int_M|R_g|\,dV_g$ requires no volume-growth hypothesis.
\end{remark}

\begin{theorem}
\label{ch05:theorem:weighted_tail_rigidity}
Let $F:M^n\looparrowright\mathbb R^{n+1}$, $n\ge2$, be a smooth two-sided stable minimal immersion, let $w\in C^\infty(M)$ be positive with $\Delta w\le0$, and let $\Psi_R$ be compactly supported Lipschitz with $\Psi_R\to1$ pointwise. Define
\begin{equation*}
D_R=\int_M|A|^2|\nabla(\sqrt w\,\Psi_R)|^2
\end{equation*}
and
\begin{equation*}
\mathcal E_R
=\int_Mw\Psi_R\langle\nabla\Psi_R,\nabla|A|^2\rangle
-\int_M|A|^2\Psi_R\langle\nabla\Psi_R,\nabla w\rangle .
\end{equation*}
If for some $0<\eta<2/n$, with $a=(1+\eta)n/(n+2)$, we have
\begin{equation*}
\liminf_{R\to\infty}\left[a|\mathcal E_R|+(1+\eta^{-1})D_R\right]=0,
\end{equation*}
then $A\equiv0$. If, in addition, $M$ is connected and complete, then $F(M)$ is an affine hyperplane.
\end{theorem}
\begin{remarkstar}
A related perspective appears in double-layer weighted cutoffs on rectifiable sets and stable minimal varifolds \cite{zeng:ch08}. The present chapter uses two cutoff scales to convert weighted tail bounds into rigidity while preserving the independent roles of concentration and cone defects; this clarifies which estimates are intrinsic to the current construction and which belong to the cited framework.
\end{remarkstar}

\begin{remark}
The two tail hypotheses are stated explicitly and require no volume-growth assumption. The proof is given in Section \ref{ch05:sec:stable_bernstein_rigidity}.
\end{remark}

\subsection{Organization of Paper}
The curvature conventions and integral stability estimates in Section \ref{ch05:section:preliminaries} provide the common basis for the subsequent arguments. Building on these identities, Section \ref{ch05:section:double_layer_composite_cutoffs} constructs the two-transition family and identifies its exact cutoff-energy tails. The approximation, coarea, Hardy, and radial-weight tools needed to control those tails are assembled in Section \ref{ch05:section:auxiliary_fundamental_lemmas}. With this preparation, Section \ref{ch05:sec:stable_bernstein_rigidity} establishes the annular-energy, volume--moment, finite-energy, and weighted tail rigidity criteria. Section \ref{ch05:sec:double_layer_green_rigidity} then treats the critical Green setting and proves a conditional closure theorem in dimension six. As applications and boundary cases, Section \ref{ch05:section:counterexample_n7_stable_minimal_hypersurface} analyzes seven-dimensional cones, while the final section derives the local weighted Michael--Simon inequality and the associated interpolation estimates.

\section{Preliminaries}\label{ch05:section:preliminaries}

In this section, we fix the curvature conventions for minimal hypersurfaces, derive the Simons identity in the form used throughout the paper, and record the improved Kato inequality and the stability quadratic form. The single-layer Lipschitz cutoff and its local integral properties are included as well.

\subsection{Minimal Hypersurfaces, Curvature Tensors and Fundamental Identities}
Let $M^n$ be a smooth immersed hypersurface inside the ambient Euclidean space $\mathbb{R}^{n+1}$. Assume $M$ is two-sided, meaning there exists a globally defined, nowhere-vanishing unit normal vector field $\nu\in\mathfrak{X}^\perp(M)$. The second fundamental form $A_p : T_p M \times T_p M \to \mathbb{R}$ is given by the Weingarten map relation
\begin{equation}\label{ch05:equation:def_second_fundamental_form(Weingarten tensor formula)}
A(X,Y)=-\langle\nabla_X\nu,Y\rangle_g,\quad \forall X,Y\in\mathfrak{X}(M).
\end{equation}
\begin{remark}
\label{ch05:remark:two_sided_global_A}
The two-sided assumption is equivalent to the triviality of the normal bundle $NM$. It provides a global unit normal, hence a globally signed scalar second fundamental form and global normal variations with arbitrary scalar speed. The normal-valued second fundamental form, $|A|^2$, and the Jacobi operator $\Delta_g+|A|_g^2$ are defined without two-sidedness. Two-sidedness is used for the stability arguments in this paper, not for the independent analytic or measure-theoretic auxiliary lemmas.
\end{remark}
Since $A$ is self-adjoint, its eigenvalues are real principal curvatures $\{\lambda_i\}_{i=1}^n$. The squared norm is
\begin{equation}\label{ch05:equation:squared_norm_A_principal}
|A|_g^2=\sum_{i=1}^n\lambda_i^2.
\end{equation}
The mean curvature is the normalized metric trace of $A$
\begin{equation}\label{ch05:equation:def_mean_curvature}
H=\frac{1}{n}\mathrm{tr}_g A=\frac{1}{n}\sum_{i=1}^n\lambda_i.
\end{equation}
A hypersurface is minimal if $H\equiv0$. This simplifies the Gauss-Codazzi system, as shown by the Ricci contraction below.
For any hypersurface $M^n\looparrowright\mathbb{R}^{n+1}$ with induced metric $g$ and second fundamental form $A$, the Gauss identity relates intrinsic Riemann curvature to extrinsic curvature data
\begin{equation}\label{ch05:eq:gauss_hypersurface_identity}
R_g(X,Y,Z,W) = A(X,Z)A(Y,W) - A(X,W)A(Y,Z).
\end{equation}
In a local orthonormal frame $\{e_1,\dots,e_n\}$, writing $R_{ijkl}:=R_g(e_i,e_j,e_k,e_l)$ and $A_{ij}:=A(e_i,e_j)$, the component decomposition is
\begin{equation}\label{ch05:eq:gauss_components}
R_{ijkl}=A_{ik}A_{jl}-A_{il}A_{jk}.
\end{equation}
The sectional curvature of the tangent plane $\sigma_{ij}=\mathrm{span}\{e_i,e_j\}$ is therefore
\begin{equation}\label{ch05:eq:gauss_sectional_components}
K_{ij}=R_{ijij}=A_{ii}A_{jj}-A_{ij}^2.
\end{equation}
When the frame is chosen to diagonalize $A=\mathrm{diag}(\lambda_1,\dots,\lambda_n)$, this reduces to the elementary product form
\begin{equation}\label{ch05:eq:gauss_sectional_diag}
K_{ij}=\lambda_i\lambda_j,\qquad i\neq j.
\end{equation}
Contracting \eqref{ch05:eq:gauss_components} on the first and fourth indices yields the Ricci tensor
\begin{equation}\label{ch05:eq:ricci_contracted_gauss}
R_{jl}=\sum_{i=1}^n R_{ijil}
=\sum_i\big(A_{ii}A_{jl}-A_{il}A_{ji}\big)
=\big(\sum_i A_{ii}\big)A_{jl}-\sum_i A_{il}A_{ji}
=nH\,A_{jl}-(A^2)_{jl},
\end{equation}
where $\sum_i A_{ii}=\mathrm{tr}_g A=nH$ by \eqref{ch05:equation:def_mean_curvature} and $(A^2)_{jl}=\sum_k A_{jk}A_{kl}$. The Codazzi equation $\nabla_i A_{jk}=\nabla_j A_{ik}$ contracts to the divergence identity
\begin{equation}\label{ch05:eq:codazzi_contracted}
(\mathrm{div}_g A)_j:=\nabla^i A_{ij}=\nabla_i A_{ji}=\nabla_j\big(\sum_i A_{ii}\big)=n\nabla_j H.
\end{equation}
For a minimal hypersurface $H\equiv0$, \eqref{ch05:eq:ricci_contracted_gauss} becomes $R_{jl}=-(A^2)_{jl}$, and \eqref{ch05:eq:codazzi_contracted} yields $\mathrm{div}_g A=0$.
In a diagonal frame $A=\mathrm{diag}(\lambda_1,\dots,\lambda_n)$, the sectional product \eqref{ch05:eq:gauss_sectional_diag} yields the $i$-th Ricci diagonal entry by summing over the transverse directions:
\begin{equation}\label{ch05:eq:ricci_diag_from_sectional}
R_{ii}=\sum_{j\neq i}K_{ij}=\sum_{j\neq i}\lambda_i\lambda_j
=\lambda_i\sum_{j\neq i}\lambda_j.
\end{equation}
Minimality yields $\sum_{j=1}^n\lambda_j=0$, hence $\sum_{j\neq i}\lambda_j=-\lambda_i$, and \eqref{ch05:eq:ricci_diag_from_sectional} reduces to
\begin{equation}\label{ch05:eq:ricci_diag_lambda_sq}
R_{ii}=-\lambda_i^2.
\end{equation}
This agrees with the contracted Gauss identity $R_{ii}=-(A^2)_{ii}=-\sum_k A_{ik}A_{ki}=-\lambda_i^2$, since $A$ is diagonal. For a general tangent vector $X=\sum_i x_i e_i$, this diagonal form yields $\mathrm{Ric}_g(X,X)=-\sum_i\lambda_i^2 x_i^2=-|A(X,\cdot)|_g^2\le0$.
\begin{remark}
\label{ch05:remark:gauss_codazzi_euclidean}
Equation \eqref{ch05:eq:gauss_hypersurface_identity} is the Gauss equation in Euclidean ambient space, where the ambient Riemann curvature vanishes. With the Weingarten convention $A=-\nabla\nu$, the Codazzi equation reads $\nabla_i A_{jk}=\nabla_j A_{ik}$. After the mean-curvature term is removed, contraction yields $\mathrm{Ric}_g=-A^{\sharp}\circ A$.
\end{remark}
\begin{corollary}
\label{ch05:corollary:ricci_negative_minimal}
Let $M^n\looparrowright\mathbb{R}^{n+1}$ be a minimal immersed hypersurface with vanishing mean curvature $H\equiv0$. For arbitrary $p\in M$ and tangent vector $X\in T_p M$, the pointwise inequality
\begin{equation}\label{ch05:equation:ricci_semi_neg}
\mathrm{Ric}_g(X,X) = -|A(X,\cdot)|_g^2 \leq 0
\end{equation}
holds, and the Ricci tensor of $M$ is globally negative semi-definite.
\end{corollary}

\begin{proof}
Fix an orthonormal frame $\{e_1,\dots,e_n\}$ at $p$. By definition of Ricci curvature
\begin{equation}\label{ch05:equation:ricci_def_contract}
\mathrm{Ric}_g(X,Z) = \sum_{i=1}^n R_g(X,e_i,Z,e_i).
\end{equation}
Substituting the Gauss identity \eqref{ch05:eq:gauss_hypersurface_identity} into the summation
\begin{equation}\label{ch05:equation:ricci_substitute_gauss}
\mathrm{Ric}_g(X,Z) = \sum_{i=1}^n \big[A(X,Z)A(e_i,e_i) - A(X,e_i)A(Z,e_i)\big].
\end{equation}
The first term contains $\sum_{i=1}^n A(e_i,e_i)=\mathrm{tr}_g A=nH$, which vanishes by minimality. Dropping this term yields
\begin{equation}\label{ch05:equation:ricci_after_H_vanish}
\mathrm{Ric}_g(X,Z) = -\sum_{i=1}^n A(X,e_i)A(Z,e_i).
\end{equation}
Setting $Z=X$ identifies the remaining sum as the squared Hilbert--Schmidt norm of $A(X,\cdot):T_p M\to\mathbb{R}$, and we obtain
\begin{equation}\label{ch05:equation:ricci_quadratic_form_final}
\mathrm{Ric}_g(X,X) = -\sum_{i=1}^n A(X,e_i)^2 = -|A(X,\cdot)|_g^2 \leq 0.
\end{equation}
\end{proof}

\begin{lemma} \label{ch05:lemma:simons_identity(minimal hypersurface curvature evolution identity)}
Let $M^n$ be a minimal hypersurface. For any $p\in M$, we have
\begin{equation}\label{ch05:eq:simons_base_identity}
\frac{1}{2}\Delta_g|A|_g^2=|\nabla_g A|_g^2-|A|_g^4.
\end{equation}\end{lemma}

\begin{remark}
\label{ch05:remark:min_simons_simplify}
Simons' identity is recorded in \cite{ch08:Simons1968}. By minimality, it reduces to \eqref{ch05:eq:simons_base_identity}. The sign of the quartic term underlies the absorption estimate controlling $|A|_g^4$ used in the rigidity arguments below.
\end{remark}

\begin{remark} \label{ch05:remark:simons_identity_global_no_constraint}
Equation \eqref{ch05:eq:simons_base_identity} holds for all minimal hypersurfaces.
\end{remark}
\begin{lemma} \label{ch05:lemma:nabla_A_pointwise_lower_bound}
Let $M^n\looparrowright\mathbb{R}^{n+1}$ be a minimal hypersurface of dimension $n\ge2$, and write $u=|A|_g$. At every point with $A\neq0$, we have
\begin{equation}\label{ch05:equation:nabla_A_lower_bound_tag2}
|\nabla_g |A|_g|_g^2 \le \frac{n}{n+2}\,|\nabla_g A|_g^2,
\end{equation}
equivalently
\begin{equation}\label{ch05:equation:nabla_A_lower_bound_tag2b}
|\nabla_g A|_g^2 \ge \frac{n+2}{n}\,|\nabla_g |A|_g|_g^2.
\end{equation}
\end{lemma}
\begin{remark}
\label{ch05:remark:nabla_A_correction_catenoid}
The improved Kato inequality appears in \cite{ch08:SchoenSimonYau1975}. The estimate \eqref{ch05:equation:nabla_A_lower_bound_tag2} compares $|\nabla_g|A|_g|_g$ with $|\nabla_g A|_g$ and is used in the stability absorption estimate below. A separate assertion $|\nabla_g A|_g^2\ge\frac{n}{n+2}|A|_g^4$ is not available: on the catenoid neck $|\nabla_g A|_g=0$ while $|A|_g^4>0$.
\end{remark}
\begin{remark} \label{ch05:remark:nabla_A_inequality_no_extra_assumption}
The estimate \eqref{ch05:equation:nabla_A_lower_bound_tag2} is a pointwise inequality valid at every non-flat point of every minimal hypersurface in $\mathbb{R}^{n+1}$; it requires no stability or two-sided assumption. It converts the weighted $|\nabla_g|A|_g|_g$ energy appearing in the stability absorption estimate into the $|\nabla_g A|_g$ energy entering the Simons identity.
\end{remark}
\begin{proposition} \label{ch05:proposition:three_equivalent_flat_conditions_minimal_hypersurface}
Let $M^n\looparrowright\mathbb{R}^{n+1}$ be a connected, complete, smooth minimal immersed hypersurface with $n\ge2$. The following three statements are pairwise equivalent:
\begin{itemize}
\item[(i)] the image of the immersion is an affine hyperplane in $\mathbb{R}^{n+1}$;
\item[(ii)] $A\equiv0$ holds globally on $M$, which is equivalent to $|A|_g\equiv0$ at every point of $M$;
\item[(iii)] All sectional curvatures of $M$ with respect to the induced metric $g$ vanish identically.
\end{itemize}\end{proposition}

\begin{proof}
We prove the closed cyclic chain $(i)\Rightarrow(ii)\Rightarrow(iii)\Rightarrow(i)$.

We first prove $(i)\Rightarrow(ii)$.
If $M$ is an affine hyperplane, its unit normal is globally constant. For every $X\in\mathfrak{X}(M)$, we have
\begin{equation}\label{ch05:equation:affine_hyper_normal_der_zero}
\nabla_X^{\mathbb{R}^{n+1}}\nu = 0.
\end{equation}
Substituting \eqref{ch05:equation:affine_hyper_normal_der_zero} into the Weingarten definition \eqref{ch05:equation:def_second_fundamental_form(Weingarten tensor formula)} yields
\begin{equation*}
A(X,Y) = -\langle \nabla_X^{\mathbb{R}^{n+1}}\nu,Y\rangle_g = 0
\end{equation*}
for all $X,Y$, hence $A\equiv0$ and $|A|_g\equiv0$.

Next, we prove $(ii)\Rightarrow(iii)$.
The sectional curvature of a tangent 2-plane $\sigma=\mathrm{span}\{X,Y\}$ is
\begin{equation}\label{ch05:equation:sectional_curvature_def}
K_g(\sigma) = \frac{R_g(X,Y,X,Y)}{|X|_g^2|Y|_g^2 - \langle X,Y\rangle_g^2}.
\end{equation}
If $A\equiv0$, the Gauss identity \eqref{ch05:eq:gauss_hypersurface_identity} yields $R_g\equiv0$, hence $K_g(\sigma)=0$ for every tangent 2-plane.

Finally, we prove $(iii)\Rightarrow(i)$.
We first show $(iii)\Rightarrow(ii)$. If all sectional curvatures vanish, then $R_g\equiv0$, and the Gauss identity yields
\begin{equation}\label{ch05:equation:zero_riemann_A_constraint}
A(X,Z)A(Y,W) - A(X,W)A(Y,Z) = 0,\quad \forall X,Y,Z,W\in\mathfrak{X}(M).
\end{equation}
At a point $p$, choose an orthonormal frame diagonalizing $A=\mathrm{diag}(\lambda_1,\dots,\lambda_n)$. In this frame \eqref{ch05:equation:zero_riemann_A_constraint} becomes
\begin{equation*}
\lambda_i\lambda_j = 0,\quad \forall\, i\neq j,
\end{equation*}
while minimality yields $\sum_i\lambda_i=0$. Together these force $\lambda_i=0$ for every $i$; hence $A(p)=0$. Since $p$ is arbitrary, $A\equiv0$ globally, i.e. $(iii)\Rightarrow(ii)$.
If $A\equiv0$, then $M$ is totally geodesic. Since $M$ is connected and complete, it coincides with an affine hyperplane, i.e. $(ii)\Rightarrow(i)$. This closes the chain and proves pairwise equivalence.
\end{proof}
\begin{remark} \label{ch05:remark:rigidity_conjecture_equivalent_to_A_zero}
The stable Bernstein rigidity conjecture is equivalent to proving $|A|_g\equiv0$ over the whole manifold $M$.
\end{remark}
\subsection{Jacobi Operator and Two-Sided Stability Condition}
The second variation of volume along normal deformations yields the Jacobi operator
\begin{equation}\label{ch05:equation:def_jacobi_operator_tag04}
L=\Delta_g+|A|_g^2:C^\infty(M)\to C^\infty(M),
\end{equation}
which combines the Laplace--Beltrami operator with the extrinsic bending term $|A|_g^2$.
We use the geometer's Laplacian $\Delta_g=\mathrm{div}_g\nabla_g$, so that $\int_M\varphi\,\Delta_g\varphi\,dV_g=-\int_M|\nabla_g\varphi|_g^2\,dV_g$ for compactly supported $\varphi$, the same sign convention as in the Simons identity \eqref{ch05:eq:simons_base_identity}.
For a normal variation $F_t(p)=\exp(t f(p)\nu(p))$ generated by a compactly supported normal speed $f\in C_c^\infty(M)$, the second variation of the $n$-dimensional volume is the quadratic form
\begin{equation}\label{ch05:eq:q_second_variation_start}
\mathcal{Q}(f,f)=-\int_M f L f\,dV_g.
\end{equation}
Expanding $L=\Delta_g+|A|_g^2$ yields
\begin{equation}\label{ch05:eq:q_expanded_two_terms}
\mathcal{Q}(f,f)=-\int_M f\Delta_g f\,dV_g-\int_M|A|_g^2 f^2\,dV_g.
\end{equation}
The first term is the Dirichlet energy. Since $\Delta_g=\mathrm{div}_g\nabla_g$ and $f$ is compactly supported, the divergence theorem on $M$ leaves no boundary contribution. Integration by parts therefore yields
\begin{equation}\label{ch05:eq:ibp_laplacian}
-\int_M f\,\mathrm{div}_g(\nabla_g f)\,dV_g
=\int_M\langle\nabla_g f,\nabla_g f\rangle_g\,dV_g
=\int_M|\nabla_g f|_g^2\,dV_g.
\end{equation}
Substituting \eqref{ch05:eq:ibp_laplacian} into \eqref{ch05:eq:q_expanded_two_terms} yields the assembled form
\begin{equation}\label{ch05:eq:q_assembled}
\mathcal{Q}(f,f)=\int_M\big(|\nabla_g f|_g^2-|A|_g^2 f^2\big)\,dV_g.
\end{equation}
An immersed hypersurface is two-sided stable if every $\varphi\in C_c^\infty(M)$ satisfies the integral inequality
\begin{equation}\label{ch05:equation:stability_quadratic_form_tag4}
\mathcal{Q}(\varphi,\varphi)=-\int_M\varphi L\varphi\,dV_g=\int_M\left(|\nabla_g\varphi|_g^2-|A|_g^2\varphi^2\right)dV_g\ge0.
\end{equation}
The two-sided hypothesis yields the trivial normal bundle, and hence this quadratic form is globally well-defined. The sign of \eqref{ch05:eq:q_assembled} is fixed by the geometer's convention $\Delta_g=\mathrm{div}_g\nabla_g$: with the opposite, analyst's sign, the Laplacian term in $L$ would acquire the opposite sign and \eqref{ch05:equation:stability_quadratic_form_tag4} would read with a plus and minus interchanged.
\begin{proposition}
\label{ch05:proposition:stability_absorption_inequality}
Let $M^n\looparrowright\mathbb{R}^{n+1}$ be a two-sided stable minimal immersed hypersurface, let $\eta\in C_c^\infty(M)$ be an arbitrary compactly supported smooth cutoff function, and let $\varepsilon\in(0,1)$ be any real parameter. Then the product function $\varphi = \eta |A|_g$ belongs to the test function class of the stability quadratic form, and the integral estimate
\begin{equation}\label{ch05:equation:ssy_absorption_general_prop}
\int_M \eta^2 |A|_g^4 \, dV_g \le (1+\varepsilon) \int_M \eta^2 |\nabla_g A|_g^2 \, dV_g + C(\varepsilon) \int_M |\nabla_g \eta|_g^2 |A|_g^2 \, dV_g
\end{equation}
holds, where the positive constant takes the explicit form
\begin{equation}\label{ch05:equation:absorption_constant_C_eps}
C(\varepsilon) = 1 + \frac{1}{\varepsilon} > 0.
\end{equation}
\end{proposition}
\begin{proof}
We first verify admissibility and establish the stability lower bound.
The product $\varphi=\eta|A|_g$ is compactly supported and Lipschitz; since $C_c^\infty(M)$ is dense in $W_0^{1,2}(M)$, the stability inequality extends to $\varphi$. Substituting into \eqref{ch05:equation:stability_quadratic_form_tag4} yields
\begin{equation}\label{ch05:equation:stability_test_substitute_prop}
\int_M |\nabla_g \varphi|_g^2 \, dV_g \ge \int_M |A|_g^2 \varphi^2 \, dV_g.
\end{equation}
Since $\varphi=\eta|A|_g$, we obtain
\begin{equation}\label{ch05:equation:rhs_quartic_curvature}
\int_M |A|_g^2 \varphi^2 \, dV_g = \int_M |A|_g^2 \cdot \big(\eta |A|_g\big)^2 \, dV_g = \int_M \eta^2 |A|_g^4 \, dV_g,
\end{equation}
and hence
\begin{equation}\label{ch05:equation:intermediate_stability_lower_bound}
\int_M |\nabla_g (\eta |A|_g)|_g^2 \, dV_g \ge \int_M \eta^2 |A|_g^4 \, dV_g.
\end{equation}
Next, we expand the gradient by the Leibniz rule.
For scalar $f,h$, we have
\begin{equation}\label{ch05:equation:leibniz_squared_gradient_general}
|\nabla_g (fh)|_g^2 = f^2 |\nabla_g h|_g^2 + 2fh \langle \nabla_g f, \nabla_g h \rangle_g + h^2 |\nabla_g f|_g^2.
\end{equation}
Taking $f=\eta$, $h=|A|_g$ yields the pointwise decomposition
\begin{equation}\label{ch05:equation:gradient_product_expand_prop}
|\nabla_g (\eta |A|_g)|_g^2 = \eta^2 |\nabla_g |A|_g|_g^2 + 2\eta |A|_g \langle \nabla_g \eta, \nabla_g |A|_g \rangle_g + |A|_g^2 |\nabla_g \eta|_g^2.
\end{equation}
Integrating \eqref{ch05:equation:gradient_product_expand_prop} over $M$ yields
\begin{equation}\begin{aligned}\label{ch05:equation:integrated_gradient_decomposition}
\int_M |\nabla_g (\eta |A|_g)|_g^2 \, dV_g
&= \int_M \eta^2 |\nabla_g |A|_g|_g^2 \, dV_g \\
&\quad + 2 \int_M \eta |A|_g \langle \nabla_g \eta, \nabla_g |A|_g \rangle_g \, dV_g \\
&\quad + \int_M |A|_g^2 |\nabla_g \eta|_g^2 \, dV_g.
\end{aligned}\end{equation}
We then bound the cross term in absolute value.
Since $\eta$ may change sign, we estimate the absolute value:
\begin{equation}\label{ch05:equation:cross_term_abs_cs_bound}
2\left|\eta |A|_g\langle\nabla_g\eta,\nabla_g|A|_g\rangle_g\right|
\le2|\eta|\,|A|_g|\nabla_g\eta|_g|\nabla_g|A|_g|_g.
\end{equation}
Applying Young's inequality and integrating, we bound the cross term.
For $a,b\in\mathbb R$ and $\varepsilon>0$, $2ab\le\varepsilon a^2+\varepsilon^{-1}b^2$. Taking $a=|\eta|\,|\nabla_g|A|_g|_g$ and $b=|A|_g|\nabla_g\eta|_g$ yields
\begin{equation}\label{ch05:equation:cross_term_final_upper_bound}
2\left|\eta |A|_g\langle\nabla_g\eta,\nabla_g|A|_g\rangle_g\right|
\le\varepsilon\eta^2|\nabla_g|A|_g|_g^2
+\varepsilon^{-1}|A|_g^2|\nabla_g\eta|_g^2.
\end{equation}
Consequently, we obtain
\begin{equation}\begin{aligned}\label{ch05:equation:cross_term_integrated_upper}
&2\int_M\eta |A|_g\langle\nabla_g\eta,\nabla_g|A|_g\rangle_g\,dV_g\\
&\quad\le2\int_M\left|\eta |A|_g\langle\nabla_g\eta,\nabla_g|A|_g\rangle_g\right|dV_g\\
&\quad\le\varepsilon\int_M\eta^2|\nabla_g|A|_g|_g^2\,dV_g
+\varepsilon^{-1}\int_M|A|_g^2|\nabla_g\eta|_g^2\,dV_g.
\end{aligned}\end{equation}
Next, we combine the terms and apply the Kato inequality.
Inserting \eqref{ch05:equation:cross_term_integrated_upper} into \eqref{ch05:equation:integrated_gradient_decomposition} and collecting like terms yields
\begin{equation}\begin{aligned}\label{ch05:equation:gradient_upper_before_kato}
&\int_M |\nabla_g (\eta |A|_g)|_g^2 \, dV_g \\
&\quad \le (1+\varepsilon) \int_M \eta^2 |\nabla_g |A|_g|_g^2 \, dV_g + \left(1 + \frac{1}{\varepsilon}\right) \int_M |\nabla_g \eta|_g^2 |A|_g^2 \, dV_g.
\end{aligned}\end{equation}
For any smooth tensor $T$, the Kato inequality
\begin{equation}\label{ch05:equation:kato_general_tensor}
|\nabla_g |T|_g|_g \le |\nabla_g T|_g
\end{equation}
holds almost everywhere away from the zero set of $T$. Taking $T=A$ and multiplying by $\eta^2$ yields
\begin{equation}\label{ch05:equation:kato_squared_weighted_prop}
\eta^2 |\nabla_g |A|_g|_g^2 \le \eta^2 |\nabla_g A|_g^2.
\end{equation}
Integrating and multiplying by $1+\varepsilon$ yields
\begin{equation}\label{ch05:equation:kato_integrated_weighted}
(1+\varepsilon) \int_M \eta^2 |\nabla_g |A|_g|_g^2 \, dV_g \le (1+\varepsilon) \int_M \eta^2 |\nabla_g A|_g^2 \, dV_g.
\end{equation}
With $C(\varepsilon)=1+\varepsilon^{-1}$, substituting \eqref{ch05:equation:kato_integrated_weighted} into \eqref{ch05:equation:gradient_upper_before_kato} yields
\begin{equation}\begin{aligned}\label{ch05:equation:gradient_upper_bound_assembled_final}
&\int_M |\nabla_g (\eta |A|_g)|_g^2 \, dV_g \\
&\quad \le (1+\varepsilon) \int_M \eta^2 |\nabla_g A|_g^2 \, dV_g + C(\varepsilon) \int_M |\nabla_g \eta|_g^2 |A|_g^2 \, dV_g.
\end{aligned}\end{equation}
Finally, we combine these estimates to close the inequality.
Combining \eqref{ch05:equation:intermediate_stability_lower_bound} and \eqref{ch05:equation:gradient_upper_bound_assembled_final} yields
\begin{equation}
\int_M \eta^2 |A|_g^4 \, dV_g \le (1+\varepsilon) \int_M \eta^2 |\nabla_g A|_g^2 \, dV_g + C(\varepsilon) \int_M |\nabla_g \eta|_g^2 |A|_g^2 \, dV_g,
\end{equation}
which is \eqref{ch05:equation:ssy_absorption_general_prop}.
\end{proof}
\begin{remark}
\label{ch05:remark:absorption_estimate_role}
The estimate transfers control from the quartic term $|A|_g^4$ to $|\nabla_g A|_g^2$, at the cost of a lower-order boundary term supported on $\nabla_g\eta$. Combined with the Simons identity and the improved Kato inequality, it closes the integral bootstrap used in the rigidity argument.
\end{remark}
\subsection{Single-Layer Lipschitz Cutoffs and Local Integral Properties}
\label{ch05:subsec:single_layer_cutoff_analysis}
Fix a base point $o\in M$, $d(p)=\mathrm{dist}_g(o,p)$, and metric balls $B_R=\{p\in M\mid d(p)<R\}$. Take $\theta\in C^\infty[0,1]$ satisfying $\theta(0)=0,\theta(1)=1$, $0\le\theta(t)\le1$ for every $t\in[0,1]$, and $\sup_{t\in[0,1]}|\theta'(t)|\le C$.
We assemble a radially supported Lipschitz truncation from the fixed transition profile $\theta$; it is smooth away from the cut locus.
\begin{definition} \label{ch05:definition:single_layer_cutoff_eta_R}
The single-layer Lipschitz cutoff function $\eta_R$ is
\begin{equation}\label{ch05:equation:def_single_layer_cutoff_tag5}
\eta_R(p)=
\begin{cases}
1, & d(p)\le R,\\
\theta\left(\dfrac{2R-d(p)}{R}\right), & R<d(p)<2R,\\
0, & d(p)\ge2R.
\end{cases}
\end{equation}
\end{definition}
We now verify the support and derivative estimate. On the inner ball $d(p)\le R$ the function is constant, $\eta_R\equiv1$, and on the outer region $d(p)\ge2R$ it is identically zero; hence
\begin{equation}\label{ch05:eq:eta_R_support}
\eta_R\equiv1\ \text{on }B_R,\qquad \eta_R\equiv0\ \text{on }M\setminus B_{2R},\qquad \mathrm{supp}\,\eta_R\subset\overline{B_{2R}}.
\end{equation}
It remains to compute the gradient on the transition annulus $R<d(p)<2R$. By the chain rule, we obtain
\begin{equation}\label{ch05:eq:eta_R_gradient_chain}
\nabla_g\eta_R(p)=\theta'\!\left(\frac{2R-d(p)}{R}\right)\nabla_g\!\left(\frac{2R-d(p)}{R}\right)
=-\frac{1}{R}\theta'\!\left(\frac{2R-d(p)}{R}\right)\nabla_g d(p).
\end{equation}
The distance function satisfies $|\nabla_g d|_g=1$ almost everywhere away from $o$ and the cut locus of $o$, which has measure zero. Taking norms in \eqref{ch05:eq:eta_R_gradient_chain} and using $\sup|\theta'|\le C$ yields
\begin{equation}\label{ch05:eq:eta_R_gradient_bound}
|\nabla_g\eta_R|_g=\frac{1}{R}\left|\theta'\!\left(\frac{2R-d(p)}{R}\right)\right||\nabla_g d|_g\le \frac{C}{R},\qquad R<d(p)<2R,
\end{equation}
and $\nabla_g\eta_R=0$ elsewhere. Thus the gradient is nonzero only in the open transition annulus, almost everywhere; equivalently, all gradient integrals may be restricted to the closed annulus. In particular, we obtain
\begin{equation}\label{ch05:eq:eta_R_gradient_support}
|\nabla_g\eta_R|_g\lesssim R^{-1},\qquad \mathrm{supp}\,\nabla_g\eta_R\subset B_{2R}\setminus B_R.
\end{equation}
\begin{remark} \label{ch05:remark:single_cutoff_support_gradient_bound}
The cutoff satisfies $0\le\eta_R\le1$, $\mathrm{supp}\,\eta_R\subset\overline{B_{2R}}$, and $|\nabla_g\eta_R|_g\lesssim R^{-1}$ with gradient supported on $B_{2R}\setminus B_R$.
\end{remark}
For any smooth scalar function $F$ over $M$, Cauchy--Schwarz on the annulus yields
\begin{equation}\label{ch05:equation:cauchy_schwarz_I1_single_cutoff}
\left|\int_{B_{2R}\setminus B_R}\eta_R \langle\nabla_g\eta_R,\nabla_g F\rangle dV_g\right|\le\left(\int_{B_{2R}\setminus B_R}\eta_R^2|\nabla_g\eta_R|^2dV_g\right)^{\frac12}\left(\int_{B_{2R}\setminus B_R}|\nabla_g F|^2dV_g\right)^{\frac12}.
\end{equation}
The first factor on the right is controlled directly by the annular volume. Since $0\le\eta_R\le1$ and $|\nabla_g\eta_R|_g\le C/R$ on the annulus $B_{2R}\setminus B_R$, we obtain
\begin{equation}\label{ch05:eq:single_layer_first_factor_eval}
\int_{B_{2R}\setminus B_R}\eta_R^2|\nabla_g\eta_R|_g^2\,dV_g
\le \frac{C^2}{R^2}\,\mathrm{Vol}_g(B_{2R}\setminus B_R).
\end{equation}
If one separately assumes $\operatorname{Vol}_g(B_{2R}\setminus B_R)\le C_vR^q$, this becomes $C^2C_vR^{q-2}$. No such volume upper bound is supplied by monotonicity alone. Young's inequality with $a=(\int|\nabla_gF|^2)^{1/2}$ and $b=(\int\eta_R^2|\nabla_g\eta_R|^2)^{1/2}$ yields
\begin{equation}\label{ch05:eq:single_layer_young_split}
\left|\int_{B_{2R}\setminus B_R}\eta_R\langle\nabla_g\eta_R,\nabla_g F\rangle_g\,dV_g\right|
\le \varepsilon\int_{B_{2R}\setminus B_R}|\nabla_g F|_g^2\,dV_g
+\frac{1}{4\varepsilon}\int_{B_{2R}\setminus B_R}\eta_R^2|\nabla_g\eta_R|_g^2\,dV_g.
\end{equation}
The second term is controlled by \eqref{ch05:eq:single_layer_first_factor_eval}. Thus the local estimate is exact, while its large-$R$ behavior depends on an independently established volume or curvature-tail hypothesis.
\begin{remark}
\label{ch05:remark:single_layer_boundary_term_dimension}
A bound $\operatorname{Vol}_g(B_{2R}\setminus B_R)\le C_vR^q$ yields a cutoff factor of order $R^{q-2}$. A logarithmic volume factor cannot be absorbed into a radius-independent constant. The two-transition construction below retains the two annuli separately and uses $\gamma>1$ only to ensure $R^\gamma>2R$.
\end{remark}

\section{Double-Layer Composite Lipschitz Cutoffs}\label{ch05:section:double_layer_composite_cutoffs}

Two adjacent transition bands, with joining values $1,\frac12,0$, replace the naive nested product of cutoffs. We construct the resulting two-transition family, compute its gradient scales, and identify the exact cutoff-energy tails that later have to be controlled.

\subsection{Two Adjacent Transition Bands}

Let $\theta\in C^\infty(\mathbb R)$ satisfy $\theta(t)=0$ for $t\le0$, $\theta(t)=1$ for $t\ge1$, $0\le\theta\le1$, and $\theta'\ge0$. Such a profile can be obtained from $\theta(t)=e(t)/(e(t)+e(1-t))$ on $0<t<1$, where $e(t)=e^{-1/t}$ for $t>0$ and $e(t)=0$ otherwise.

\begin{definition}
\label{ch05:definition:double_layer_cutoff_Psi_R}
Let $d=\operatorname{dist}_g(o,\cdot)$, $\gamma>1$, and $R>2^{1/(\gamma-1)}$, so that $R^\gamma>2R$. Define
\begin{equation*}
\Psi_R(d)=
\begin{cases}
1,&0\le d\le R,\\[3pt]
1-\dfrac12\theta\!\left(\dfrac{d-R}{R}\right),&R<d<2R,\\[6pt]
\dfrac12\theta\!\left(\dfrac{R^\gamma-d}{R^\gamma-2R}\right),&2R\le d<R^\gamma,\\[6pt]
0,&d\ge R^\gamma.
\end{cases}
\end{equation*}
\end{definition}

\begin{theorem}
\label{ch05:theorem:two_transition_cutoff}
Assume that $M$ is complete, or more generally that its closed bounded metric balls are compact. For $\gamma>1$ and sufficiently large $R$, there is a compactly supported Lipschitz radial cutoff $\Psi_R$ with two disjoint transition bands, joining values $1,\frac12,0$, and
\begin{equation*}
|\nabla\Psi_R|\le CR^{-1}\mathbf 1_{\{R<d<2R\}}
+CR^{-\gamma}\mathbf 1_{\{2R<d<R^\gamma\}}
\qquad\text{a.e.}
\end{equation*}
It is smooth where $d$ is smooth and can be approximated on compact sets by smooth admissible test functions. Moreover $\Psi_R\to1$ pointwise as $R\to\infty$.
\end{theorem}

\begin{proof}
We first verify continuity at the two joins and then compute each transition derivative.
At $d=R$, the inner transition yields $1-\frac12\theta(0)=1$; at $d=2R$, it yields $1-\frac12\theta(1)=\frac12$, matching the plateau and the outer value $\frac12\theta(1)=\frac12$. At $d=R^\gamma$, the outer value is $\frac12\theta(0)=0$. Thus $\Psi_R$ is continuous and nonincreasing in $d$. The ranges are respectively $[1/2,1]$ and $[0,1/2]$ on the two transition bands.

Since $|\nabla d|=1$ almost everywhere, the chain rule yields
\begin{equation*}
\nabla\Psi_R=-\frac{\theta'((d-R)/R)}{2R}\nabla d
\quad(R<d<2R),
\end{equation*}
and
\begin{equation*}
\nabla\Psi_R=-\frac{\theta'((R^\gamma-d)/(R^\gamma-2R))}{2(R^\gamma-2R)}\nabla d
\quad(2R<d<R^\gamma).
\end{equation*}
Outside these bands the gradient is zero. With $C_\theta=\sup|\theta'|$ and $R^\gamma-2R\ge\frac12R^\gamma$ for large $R$, this proves the two gradient estimates. Their open supports are disjoint.

The distance function is smooth away from the cut locus, and $\Psi_R$ is smooth there. It is globally Lipschitz because the one-dimensional profile is Lipschitz and $d$ is $1$-Lipschitz. On any compact set, mollification in finitely many charts yields smooth functions converging uniformly, with gradients converging in $L^2$; these are admissible for the stability inequality after the same limiting argument. Finally, for a fixed $p$, $R>d(p)$ eventually, and then $\Psi_R(p)=1$.
\end{proof}

\begin{remark}
The outer profile uses $R^\gamma-d$, not $d-2R$. The latter would increase from $0$ to $\frac12$ and would fail to join the zero exterior value continuously. The inner cutoff $\eta_R$ is not multiplied by $\zeta_R$; both transitions belong to the single function $\Psi_R$.
\end{remark}

\subsection{Gradient Energy and Tail Bookkeeping}

For every $R$ large enough, Theorem \ref{ch05:theorem:two_transition_cutoff} yields
\begin{equation}
\label{ch05:equation:two_layer_D_bound}
D_{\Psi_R}
\le C^2R^{-2}\int_{R<d<2R}|A|^2
+C^2R^{-2\gamma}\int_{2R<d<R^\gamma}|A|^2.
\end{equation}
If $\mathcal A_2:=\int_M|A|^2<\infty$, then both annular integrals are bounded by the tail $\int_{d>R}|A|^2$, which tends to zero by dominated convergence. Hence
\begin{equation}
\label{ch05:equation:two_layer_D_vanishing}
D_{\Psi_R}\le C^2(R^{-2}+R^{-2\gamma})\int_{d>R}|A|^2
=o(1).
\end{equation}
This implication combines global $|A|^2$ integrability with dominated convergence.

The coarea formula in the same notation reads
\begin{equation*}
\int_{\{R<d<2R\}}|A|^2\,dV_g
=\int_R^{2R}\int_{\{d=r\}}|A|^2
\frac{d\mathcal H^{n-1}}{|\nabla d|}\,dr,
\qquad |\nabla d|=1\ \text{a.e.}
\end{equation*}
There is no additional universal factor $r^{n-1}$: the geometry of the geodesic spheres is already contained in $\mathcal H^{n-1}(\{d=r\})$ and its radial variation.

\section{Fundamental Auxiliary Lemmas}\label{ch05:section:auxiliary_fundamental_lemmas}

In this section, we assemble the auxiliary tools used to control those tails: the monotonicity formula and volume-shell integration, a Stieltjes integration lemma, weighted Sobolev approximation, coarea and radial Hardy computations, and the superharmonicity of explicit ambient radial weights.

\subsection{Monotonicity and Volume--Shell Integration}

\begin{proposition}
\label{ch05:lemma:volume_growth_upper_bound_stable_minimal}
Let $V$ be a stationary integral $n$-varifold in an open set containing $\overline B_R(x)$. Then
\begin{equation*}
\frac{\|V\|(B_r(x))}{\omega_nr^n}-\frac{\|V\|(B_s(x))}{\omega_ns^n}
=\frac1{\omega_n}\int_{B_r(x)\setminus B_s(x)}
\frac{|D^\perp\rho|^2}{\rho^n}\,d\|V\|\ge0,
\qquad 0<s<r\le R.
\end{equation*}
If $x\in\operatorname{spt}\|V\|$ and $\Theta_V(x)\ge1$, it follows that $\|V\|(B_r(x))\ge\omega_nr^n$. No finite upper bound for $r^{-n}\|V\|(B_r(x))$ follows without an upper mass or volume-growth hypothesis.
\end{proposition}

\begin{remark}
The monotonicity formula is recorded in \cite[Section 5.1]{ch08:Allard1972}. Intrinsic geodesic balls and intersections with ambient balls must be specified separately in every application. Monotonicity alone does not give a universal $\operatorname{Vol}(B_R)\le CR^n\log R$ estimate.
\end{remark}

\begin{lemma}
\label{ch05:lemma:volume_shell_integrated}
On a complete Riemannian manifold $M$, let $d=\operatorname{dist}_g(o,\cdot)$, $V(r)=\operatorname{Vol}(\{d<r\})$, and $S(r)=\mathcal H^{n-1}(\{d=r\})$. Then $V$ is absolutely continuous on every compact interval, $V'(r)=S(r)$ for almost every $r$, and
\begin{equation*}
V(b)-V(a)=\int_a^bS(r)\,dr
\end{equation*}
for every $a<b$. If $V(r)\le Cr^q$ for all $r>0$, then for every $a>1$, we have
\begin{equation*}
\int_R^{aR}S(r)\,dr\le C a^qR^q,
\qquad
\frac1{(a-1)R}\int_R^{aR}S(r)\,dr
\le \frac{Ca^q}{a-1}R^{q-1}.
\end{equation*}
There need not exist a constant for which $S(r)\le C'r^{q-1}$ at every radius.
\end{lemma}

\begin{proof}
The coarea formula for the $1$-Lipschitz function $d$ yields $V(t)=\int_0^tS(r)\,dr$ for every $t>0$. Thus $S\in L^1_{\mathrm{loc}}(0,\infty)$, $V$ is absolutely continuous on compact intervals, and $V'=S$ almost everywhere. Monotonicity of $V$ yields $V(R)\ge0$, hence $\int_R^{aR}S=V(aR)-V(R)\le V(aR)\le Ca^qR^q$. Division by $(a-1)R$ yields the average estimate. A monotone function can have arbitrarily narrow intervals with large derivative, which shows that the pointwise assertion cannot be obtained by differentiating an inequality.
\end{proof}

\begin{lemma}
\label{ch05:lemma:stieltjes_volume_weight}
Suppose $V$ is nondecreasing and right-continuous, $V(r)\le Cr^q$, and $f\in C^1(0,\infty)$ is nonnegative with $f'\le0$ and $f(R)V(R)\to0$ as $R\to\infty$. Assume additionally that $f(0^+)V(0^+)$ exists and is finite, and that $(-f')V\in L^1(0,\infty)$. Then
\begin{equation*}
\int_0^\infty f(r)\,dV(r)
=-f(0^+)V(0^+)+\int_0^\infty(-f'(r))V(r)\,dr,
\end{equation*}
with both sides finite. In particular, the right side can be estimated using $V(r)\le Cr^q$ without asserting a shell bound at every radius.
\end{lemma}

\begin{proof}
For $0<a<b<\infty$, the Lebesgue--Stieltjes product rule yields
\begin{equation*}
\int_{(a,b]}f\,dV=f(b)V(b)-f(a)V(a)-\int_{(a,b]}V(r)f'(r)\,dr.
\end{equation*}
Rearrange and let $a\downarrow0$, $b\uparrow\infty$. The endpoint assumption removes the upper boundary term; the lower terms give the displayed finite-part formula.
\end{proof}

\subsection{Weighted Sobolev Approximation}

Let $w>0$ be continuous and define
\begin{equation*}
\|u\|_{\mathcal H_w}^2
=\int_M|\nabla u|^2\,dV_g+\int_Mw|u|^2\,dV_g.
\end{equation*}
The unweighted Dirichlet norm and weighted $L^2$ norm must be estimated simultaneously.

\begin{proposition}
\label{ch05:proposition:density_compact_smooth_in_weighted_space}
Let $u\in H^1_{\mathrm{loc}}(M)$ have finite $\|u\|_{\mathcal H_w}$. Suppose there are $R_k\to\infty$ and compactly supported Lipschitz $\chi_k$ such that $0\le\chi_k\le1$, $\chi_k=1$ on $B_{R_k}$, $\chi_k\to1$ pointwise, and
\begin{equation*}
\int_M|u|^2|\nabla\chi_k|^2\,dV_g\to0.
\end{equation*}
Then $u\chi_k\to u$ in $\mathcal H_w$. Consequently $u$ is approximated in that norm by $C_c^\infty(M)$ after local mollification. Under the standing completeness assumption of this paper (or, more generally, when closed metric balls are compact), a sufficient condition for the displayed gradient-tail hypothesis is
\begin{equation*}
\liminf_{R\to\infty}R^{-2}\int_{d>R}|u|^2\,dV_g=0.
\end{equation*}
\end{proposition}

\begin{proof}
First, $|u\chi_k-u|^2w\le|u|^2w$ and $(1-\chi_k)u\to0$ pointwise; therefore weighted $L^2$ convergence follows by dominated convergence. Next, we compute
\begin{equation*}
\nabla(u\chi_k-u)=(\chi_k-1)\nabla u+u\nabla\chi_k.
\end{equation*}
The first term tends to zero in unweighted $L^2$ by dominated convergence, and the second by the explicit hypothesis. Hence $u\chi_k\to u$ in $\mathcal H_w$.

The product $u\chi_k$ has compact support and finite ordinary $H^1$ norm on that support. Local mollification in finitely many coordinate charts yields smooth compactly supported functions converging in unweighted $H^1$ on a fixed compact neighborhood; since $w$ is continuous and bounded there, convergence also holds in weighted $L^2$.

For the sufficient condition, choose a radial Lipschitz cutoff equal to $1$ on $B_R$, zero outside $B_{2R}$, and with $|\nabla\chi_R|\le2/R$ on $B_{2R}\setminus B_R$. Then
\begin{equation*}
\int_M|u|^2|\nabla\chi_R|^2
\le4R^{-2}\int_{d>R}|u|^2.
\end{equation*}
The liminf condition supplies a sequence $R_k\to\infty$ for which this tends to zero.
\end{proof}

\begin{remark}
The completion of $C_c^\infty(M)$ in $\mathcal H_w$ is always well-defined, but it need not coincide with every function of finite $\mathcal H_w$ norm. A weight times a function can remain finite while the unweighted gradient cost $u\nabla\chi_R$ does not tend to zero. The density conclusion therefore applies to functions satisfying the displayed gradient-tail hypothesis.
\end{remark}

\subsection{Coarea and Radial Hardy Calculations}

\begin{proposition}
\label{ch05:prop:sphere_derivative_jacobian}
For a smooth distance function $d$ with $|\nabla d|=1$ and a smooth $\varphi$, we have
\begin{equation*}
\frac{d}{dr}\int_{\{d=r\}}\varphi^2\,d\mathcal H^{n-1}
=2\int_{\{d=r\}}\varphi\,\partial_r\varphi\,d\mathcal H^{n-1}
+\int_{\{d=r\}}\varphi^2\Delta d\,d\mathcal H^{n-1},
\end{equation*}
wherever the level sets are smooth. In Euclidean polar coordinates, $\Delta d=(n-1)/r$, and the same formula follows from $dS=r^{n-1}d\omega$.
\end{proposition}

\begin{proof}
The first variation of the level-set measure is $\Delta d$, while differentiation of the integrand yields $2\varphi\partial_r\varphi$. Alternatively, coarea applied to $\operatorname{div}(\varphi^2\partial_r)$ yields the same two terms. Omitting the second term is only justified when the level-set measure is stationary in $r$.
\end{proof}

\begin{proposition}
\label{ch05:theorem:weighted_hardy_inequality}
For $n\ge3$ and $f\in C_c^\infty(\mathbb R^n)$, we have
\begin{equation*}
\int_{\mathbb R^n}\frac{|f|^2}{|x|^2}\,dx
\le\frac4{(n-2)^2}\int_{\mathbb R^n}|\nabla f|^2\,dx.
\end{equation*}
For $f\in C_c^\infty(0,\infty)$ in dimension seven, we have
\begin{equation*}
\int_0^\infty\rho^6|f'|^2\,d\rho
\ge\frac{25}{4}\int_0^\infty\rho^4|f|^2\,d\rho.
\end{equation*}
\end{proposition}

\begin{proof}
For each $\omega\in\mathbb S^{n-1}$, put $F_\omega(\rho)=f(\rho\omega)$. If $f$ is not radial, we work direction by direction. On $0<\varepsilon<R<\infty$, integration by parts yields
\begin{equation*}
\int_\varepsilon^R\rho^{n-3}F_\omega^2\,d\rho
=\left.\frac{\rho^{n-2}F_\omega^2}{n-2}\right|_\varepsilon^R
-\frac2{n-2}\int_\varepsilon^R\rho^{n-2}F_\omega F_\omega'\,d\rho.
\end{equation*}
Let $R\to\infty$ and $\varepsilon\downarrow0$. Compact support removes the upper endpoint, while $n\ge3$ yields $\varepsilon^{n-2}F_\omega(\varepsilon)^2\to0$. Hence
\begin{equation*}
\int_0^\infty\rho^{n-3}F_\omega^2
=-\frac2{n-2}\int_0^\infty\rho^{n-2}F_\omega F_\omega'.
\end{equation*}
If the left side is zero, Hardy is immediate. Otherwise Cauchy--Schwarz yields
\begin{equation*}
\int_0^\infty\rho^{n-3}F_\omega^2
\le\frac2{n-2}
\left(\int_0^\infty\rho^{n-1}(F_\omega')^2\right)^{1/2}
\left(\int_0^\infty\rho^{n-3}F_\omega^2\right)^{1/2}.
\end{equation*}
Dividing by the positive second factor and squaring yields
\begin{equation*}
\int_0^\infty\rho^{n-3}F_\omega^2
\le\frac4{(n-2)^2}\int_0^\infty\rho^{n-1}(F_\omega')^2.
\end{equation*}
Finally, integrate over $\omega\in\mathbb S^{n-1}$ and use $dx=\rho^{n-1}d\rho\,d\omega$ and $|\partial_\rho f|\le|\nabla f|$. This proves the first assertion. For a compactly supported $f$ on $(0,\infty)$, take $n=7$ in the same computation to obtain the second assertion. The factor $\rho^{n-1}$ in the polar volume element is essential. A manifold-wide ray version requires control of the corresponding Jacobian and cut-locus decomposition.
\end{proof}

\begin{remark}
For $p\in\mathbb R$, $\int_1^\infty r^p\log r\,dr$ converges exactly when $p<-1$. At $0$, the integral $\int_0^1r^p|\log r|\,dr$ converges exactly when $p>-1$. The directions are reversed at the two endpoints.
\end{remark}

\subsection{Ambient Radial Weights on a Minimal Immersion}

Let $r(x)=|x-p|$ be ambient Euclidean distance on a minimal immersion $F:M^n\to\mathbb R^{n+1}$. Since $\Delta_M F=0$, we have
\begin{equation}
\label{ch05:equation:ambient_r2_laplacian}
\tfrac12\Delta_Mr^2=n.
\end{equation}
On $r>0$, expanding $\Delta_Mr^2=2r\Delta_Mr+2|\nabla^Mr|^2$ yields
\begin{equation}
\label{ch05:equation:ambient_r_laplacian}
\Delta_Mr=\frac{n-|\nabla^Mr|^2}{r}
=\frac{n-1+|\nabla^\perp r|^2}{r}
\ge\frac{n-1}{r}.
\end{equation}
This is an ambient-distance identity, not an assertion about intrinsic $\operatorname{dist}_g(o,\cdot)$.

\begin{proposition}
\label{ch05:proposition:ambient_weight_superharmonic}
For $n\ge3$ and $w(r)=(1+r^2)^{-\delta}$ with $\delta>0$ and $0<\delta\le(n-2)/2$, we have
\begin{equation*}
\Delta_Mw
\le(1+r^2)^{-\delta-2}
\left[-2\delta n+2\delta(2\delta+2-n)r^2\right]\le0
\end{equation*}
on $r>0$, and hence everywhere by continuity. When $n=4$ and $\delta=1$, this becomes $\Delta_Mw\le-8(1+r^2)^{-3}$. The reverse inequality cannot be inferred from $\operatorname{Ric}_g\le0$ for the intrinsic distance Laplacian.
\end{proposition}

\begin{proof}
Direct differentiation yields
\begin{equation*}
w'=-2\delta r(1+r^2)^{-\delta-1},\qquad
w''=-2\delta(1+r^2)^{-\delta-1}
+4\delta(\delta+1)r^2(1+r^2)^{-\delta-2}.
\end{equation*}
Since $w'\le0$ and $\Delta_Mr\ge(n-1)/r$, it follows that
\begin{equation*}
\Delta_Mw=w''+w'\Delta_Mr
\le w''+\frac{n-1}{r}w'.
\end{equation*}
Substitution and factoring $(1+r^2)^{-\delta-2}$ yields the displayed bracket. Both its constant term and its coefficient of $r^2$ are nonpositive when $2\delta+2-n\le0$. Since $w\in C^\infty$, the inequality extends continuously to $r=0$. The dimension-four statement follows by substituting $n=4,\delta=1$.
\end{proof}

\section{Stable Bernstein Rigidity}\label{ch05:sec:stable_bernstein_rigidity}

With these preparations in place, we turn to the rigidity criteria themselves. The absorption argument first appears in its unweighted form, then in a power-family version, and finally in the weighted Green setting, where the exact Green identity determines the sign structure of the error terms.

\subsection{Explicit Unweighted Absorption}

Write $h=|A|$ and define
\begin{equation*}
K_\Psi=\int_M\Psi^2|\nabla h|^2,
\qquad
X_\Psi=\int_Mh\Psi\langle\nabla h,\nabla\Psi\rangle.
\end{equation*}
The quantities $Q_\Psi,G_\Psi,D_\Psi$ are as in the introduction, and $\kappa=n/(n+2)$.

\begin{theorem}
\label{ch05:theorem:sharp_cutoff_absorption}
Let $M^n\looparrowright\mathbb R^{n+1}$, $n\ge2$, be a smooth two-sided stable minimal immersion, and let $\Psi$ be compactly supported Lipschitz. Then
\begin{equation*}
Q_\Psi\le\left(\frac n2+\sqrt{2n}-\sqrt{\frac2n}\right)D_\Psi.
\end{equation*}
In particular, if $\Psi_R$ is a sequence of such cutoffs with $\Psi_R\to1$ pointwise and $D_{\Psi_R}\to0$, then $A\equiv0$. If $M$ is connected and complete, its image is an affine hyperplane.
\end{theorem}

\begin{proof}
We separate the algebraic identities from the limiting argument. Put $h=|A|$.

We first verify the admissibility of the Lipschitz test function. On $\{h>0\}$, $h$ is smooth and $|\nabla h|\le|\nabla A|$. Across $\{h=0\}$, the function $h$ is locally Lipschitz because it is the norm of a smooth tensor. Hence $\Psi h$ is compactly supported Lipschitz. Mollification in finitely many coordinate charts, followed by a fixed compactly supported localization, yields smooth admissible functions converging uniformly and in $W^{1,2}$ on a compact neighborhood of $\operatorname{supp}\Psi$. Stability therefore holds for $\Psi h$:
\begin{equation}
\label{ch05:equation:unweighted_stability_expanded}
Q_\Psi\le\int_M|\nabla(\Psi h)|^2
=K_\Psi+2X_\Psi+D_\Psi .
\end{equation}
No assumption that $h$ is smooth at its zero set is needed.

Next, we insert the exact Simons identity. Multiplying
\begin{equation}
\tfrac12\Delta(h^2)=|\nabla A|^2-h^4
\end{equation}
by $\Psi^2$ and integrating by parts yields
\begin{align}
G_\Psi-Q_\Psi
&=-\frac12\int_M\langle\nabla(\Psi^2),\nabla(h^2)\rangle\\
&=-2\int_Mh\Psi\langle\nabla\Psi,\nabla h\rangle
=-2X_\Psi .
\end{align}
Thus
\begin{equation}
\label{ch05:equation:unweighted_simons_expanded}
Q_\Psi=G_\Psi+2X_\Psi .
\end{equation}
Substitution into \eqref{ch05:equation:unweighted_stability_expanded} eliminates the signed cross term:
\begin{equation}
G_\Psi\le K_\Psi+D_\Psi .
\end{equation}
The improved Kato inequality yields $K_\Psi\le\kappa G_\Psi$, where $\kappa=n/(n+2)<1$. Consequently, we have
\begin{equation}
\label{ch05:equation:sharp_G_bound}
G_\Psi\le\frac1{1-\kappa}D_\Psi=\frac{n+2}{2}D_\Psi .
\end{equation}
All these integrals are finite: $\Psi$ has compact support, $A$ is smooth, and the support has finite volume.

We then estimate the quartic term, retaining the Young parameter. For every $\alpha>0$, we have
\begin{equation}
2X_\Psi\le\alpha K_\Psi+\alpha^{-1}D_\Psi .
\end{equation}
Using \eqref{ch05:equation:unweighted_simons_expanded}, $K_\Psi\le\kappa G_\Psi$, and \eqref{ch05:equation:sharp_G_bound}, we obtain
\begin{align}
Q_\Psi
&\le G_\Psi+\alpha K_\Psi+\alpha^{-1}D_\Psi\\
&\le(1+\alpha\kappa)G_\Psi+\alpha^{-1}D_\Psi\\
&\le\left(\frac{1+\alpha\kappa}{1-\kappa}+\alpha^{-1}\right)D_\Psi .
\end{align}
The optimal choice is $\alpha=\sqrt{2/n}$. With $\kappa=n/(n+2)$, the coefficient
\begin{equation}
f(\alpha)=\frac{1+\alpha\kappa}{1-\kappa}+\alpha^{-1}
\end{equation}
satisfies $f'(\alpha)=\kappa(1-\kappa)^{-1}-\alpha^{-2}$ and $f''(\alpha)>0$, and therefore its global minimum occurs at $\alpha=\sqrt{(1-\kappa)/\kappa}=\sqrt{2/n}$. Substitution yields the stated estimate
\begin{equation}
Q_\Psi\le\left(\frac n2+\sqrt{2n}-\sqrt{\frac2n}\right)D_\Psi .
\end{equation}
The simpler choice $\alpha=1$ recovers $Q_\Psi\le(n+2)D_\Psi$, which is not needed for the rigidity conclusion.

Finally, we deduce total geodesy when the cutoff energy vanishes. Assume $\Psi_R\to1$ pointwise and $D_{\Psi_R}\to0$. Then $Q_{\Psi_R}\to0$. Since $\Psi_R^2h^4\to h^4$ pointwise and the integrands are nonnegative, Fatou's lemma yields
\begin{equation}
\int_Mh^4\le\liminf_{R\to\infty}Q_{\Psi_R}=0 .
\end{equation}
Thus $h=0$ everywhere. A connected complete totally geodesic immersion has an affine hyperplane as its image, proving the final assertion.
\end{proof}

\begin{proof}[Proof of Theorem \ref{ch05:theorem:vanishing_cutoff_energy_rigidity}]
 Its integral inequality and its limiting conclusion are precisely Theorem \ref{ch05:theorem:sharp_cutoff_absorption}. Connectedness and completeness convert $A\equiv0$ into the stated affine-hyperplane conclusion.
\end{proof}

\begin{proposition}
\label{ch05:prop:finite_energy_green_tail_rate}
Let $M^n\looparrowright\mathbb R^{n+1}$, $n\ge2$, be a connected complete two-sided stable minimal immersion with $\int_M|A|^2<\infty$, and let $\Psi_R$ be the two-transition family. Then, writing $T(R)=\int_{\{d>R\}}|A|^2\,dV_g$, we obtain
\begin{equation*}
\left|\int_M\Psi_R\langle\nabla\Psi_R,\nabla|A|^2\rangle\,dV_g\right|
\le\sqrt{2n}\,D_{\Psi_R}
\le\sqrt{2n}\,C^2\bigl(R^{-2}+R^{-2\gamma}\bigr)T(R)
\longrightarrow0 .
\end{equation*}
\end{proposition}

\begin{proof}
Write $h=|A|$. For every compactly supported Lipschitz $\Psi$, Step 2 of the proof of Theorem \ref{ch05:theorem:sharp_cutoff_absorption} gives $G_\Psi\le K_\Psi+D_\Psi$, and improved Kato yields $K_\Psi\le\kappa G_\Psi$ with $\kappa=n/(n+2)$. Consequently, we obtain
\begin{equation*}
(1-\kappa)G_\Psi\le D_\Psi,
\qquad
K_\Psi\le\frac{\kappa}{1-\kappa}D_\Psi=\frac n2D_\Psi .
\end{equation*}
Cauchy--Schwarz then gives
\begin{equation*}
\left|\int_M\Psi\langle\nabla\Psi,\nabla h^2\rangle\right|
=\left|2\int_Mh\Psi\langle\nabla\Psi,\nabla h\rangle\right|
\le2D_\Psi^{1/2}K_\Psi^{1/2}
\le\sqrt{2n}\,D_\Psi .
\end{equation*}
The two-transition estimate $D_{\Psi_R}\le C^2(R^{-2}+R^{-2\gamma})T(R)$ of Section \ref{ch05:section:double_layer_composite_cutoffs} and dominated convergence $T(R)\to0$ complete the proof.
\end{proof}

\begin{proof}[Proof of Theorem \ref{ch05:corollary:finite_energy_rigidity}]
The Green-tail assertion without any additional hypothesis is Proposition \ref{ch05:prop:finite_energy_green_tail_rate}; we now prove the remaining statements, including the sharper two-tail rate under the additional gradient hypothesis.
 Write $h=|A|$ and set
\begin{equation}
\mathcal A_2=\int_Mh^2\,dV_g<\infty,
\qquad T(R)=\int_{\{d>R\}}h^2\,dV_g .
\end{equation}
The sets $\{d>R\}$ decrease to the empty set, and $h^2\mathbf1_{\{d>R\}}$ is dominated by the integrable function $h^2$. Dominated convergence therefore yields
\begin{equation}
\label{ch05:eq:finite_energy_tail_revised}
0\le T(R)\le\mathcal A_2,
\qquad \lim_{R\to\infty}T(R)=0 .
\end{equation}

For the two-transition cutoff, the two gradient bands are disjoint. Their estimates give
\begin{equation}
D_{\Psi_R}
\le C^2R^{-2}\int_{\{R<d<2R\}}h^2
+C^2R^{-2\gamma}\int_{\{2R<d<R^\gamma\}}h^2 .
\end{equation}
Both domains are contained in $\{d>R\}$, and consequently
\begin{equation}
0\le D_{\Psi_R}
\le C^2(R^{-2}+R^{-2\gamma})T(R).
\end{equation}
Because $\gamma>1$, the scalar prefactor is bounded for all sufficiently large $R$; hence \eqref{ch05:eq:finite_energy_tail_revised} implies $D_{\Psi_R}\to0$. Notice that this argument uses integrability of $h^2$, not a volume-growth hypothesis.

For each fixed $p$, $R>d(p)$ eventually, and therefore $\Psi_R(p)=1$ eventually. Theorem \ref{ch05:theorem:sharp_cutoff_absorption} now yields
\begin{equation}
0\le Q_{\Psi_R}\le\left(\frac n2+\sqrt{2n}-\sqrt{\frac2n}\right)D_{\Psi_R}\to0 .
\end{equation}
Fatou's lemma yields $\int_Mh^4=0$, and hence $A\equiv0$. Connectedness, completeness, and total geodesy identify $F(M)$ with an affine hyperplane.

Finally, we verify the auxiliary Green-tail estimate recorded in the theorem, under its additional hypothesis $\int_M|\nabla A|^2<\infty$. Since $\gamma>1$, the common scale $s=\min(1,\gamma)$ is actually $1$, and
\begin{equation}
|\nabla\Psi_R|\le CR^{-1}\mathbf1_{\{d>R\}} .
\end{equation}
Using $\nabla(h^2)=2h\nabla h$, $|\nabla h|\le|\nabla A|$, and Cauchy--Schwarz, we get
\begin{align}
\left|\int_M\Psi_R\langle\nabla\Psi_R,\nabla h^2\rangle\right|
&\le CR^{-1}\int_{\{d>R\}}h|\nabla A|\\
&\le CR^{-1}T(R)^{1/2}
\left(\int_{\{d>R\}}|\nabla A|^2\right)^{1/2}.
\end{align}
Writing $\widetilde T(R)=\int_{\{d>R\}}|\nabla A|^2$, the last bound is $CR^{-1}T(R)^{1/2}\widetilde T(R)^{1/2}$. Both tails tend to zero under the additional global $|\nabla A|$ energy hypothesis, which proves the final assertion of the theorem.
\end{proof}

\begin{proof}[Proof of Theorem \ref{ch05:theorem:quadratic_energy_growth_rigidity}]
Write $h=|A|$ and $\mathcal A_R=B_R\setminus B_{R/2}$. Use the single-layer cutoff $\eta_{R/2}$ from Definition \ref{ch05:definition:single_layer_cutoff_eta_R}. It equals $1$ on $B_{R/2}$, vanishes outside $B_R$, and satisfies
\begin{equation}
|\nabla\eta_{R/2}|\le 2CR^{-1}\mathbf 1_{\mathcal A_R}
\qquad\text{a.e.}
\end{equation}
Consequently, we have
\begin{equation}
0\le D_{\eta_{R/2}}
=\int_Mh^2|\nabla\eta_{R/2}|^2
\le 4C^2R^{-2}\int_{\mathcal A_R}h^2\,dV_g .
\end{equation}
The liminf hypothesis supplies $R_j\to\infty$ for which the right side tends to zero. For every fixed $p\in M$, $\eta_{R_j/2}(p)=1$ whenever $R_j>2d(p)$. The vanishing-cutoff criterion in Theorem \ref{ch05:theorem:vanishing_cutoff_energy_rigidity} now yields $A\equiv0$ and identifies the image with an affine hyperplane.

Subquadratic growth of the whole ball energy implies the annular hypothesis. Finite global energy also suffices because
\begin{equation}
R^{-2}\int_{\mathcal A_R}h^2
\le R^{-2}\int_{\{d>R/2\}}h^2\longrightarrow0 .
\end{equation}
Thus the annular formulation includes the finite-energy flatness assertion without any doubling comparison.
\end{proof}

\begin{proof}[Proof of Theorem \ref{ch05:theorem:moment_volume_rigidity}]
Write $h=|A|$ and define the $L^p$ tail norm
\begin{equation}
\tau_p(R)=\left(\int_{\{d>R\}}h^p\,dV_g\right)^{1/p}.
\end{equation}
Since $h\in L^p(M)$, dominated convergence yields $\tau_p(R)\to0$. Along the volume sequence, H\"older's inequality on $\mathcal A_{R_j}$ yields
\begin{align}
\int_{\mathcal A_{R_j}}h^2\,dV_g
&\le \left(\int_{\mathcal A_{R_j}}h^p\,dV_g\right)^{2/p}
\operatorname{Vol}(\mathcal A_{R_j})^{1-2/p}\\
&\le C\tau_p(R_j/2)^2R_j^{q(1-2/p)} .
\end{align}
Consequently, we obtain
\begin{equation}
R_j^{-2}\int_{\mathcal A_{R_j}}h^2\,dV_g
\le C\tau_p(R_j/2)^2R_j^\kappa,
\qquad \kappa=q\left(1-\frac2p\right)-2 .
\end{equation}
If $q<2p/(p-2)$, then $\kappa<0$ and the right side tends to zero along $R_j$. At the critical exponent $q=2p/(p-2)$, we have $\kappa=0$, and $\tau_p(R_j/2)\to0$ again yields the annular hypothesis of Theorem \ref{ch05:theorem:quadratic_energy_growth_rigidity} along the sequence. Hence $A\equiv0$. The final assertion in the theorem follows from the same estimate without requiring global $L^p$ membership beyond the stated tail condition.
\end{proof}

\begin{proposition}
\label{ch05:prop:ambient_decay_properness_rigidity}
Let $F:M^n\looparrowright\mathbb R^{n+1}$, $n\ge2$, be a connected complete two-sided stable minimal immersion, $o\in F(M)$, $r(x)=|F(x)-o|$, and $d$ the intrinsic distance. Suppose that
\begin{enumerate}
\item $|A|(x)\le C(1+r(x))^{-\alpha}$ for some $\alpha>0$;
\item there is a nondecreasing $\varphi:[0,\infty)\to[0,\infty)$ with $\varphi(R)\to\infty$ such that $r(x)\ge\varphi(d(x))$;
\item $\operatorname{Vol}(B_{R_j})\le C_0R_j^q$ along a sequence $R_j\to\infty$;
\item $\displaystyle\liminf_{j\to\infty}R_j^{q-2}\bigl(1+\varphi(R_j/2)\bigr)^{-2\alpha}=0$.
\end{enumerate}
Then $A\equiv0$ and $F(M)$ is an affine hyperplane.
\end{proposition}

\begin{proof}
On $\mathcal A_R=\{R/2<d<R\}$, hypothesis (2) gives $r\ge\varphi(R/2)$, and hence
\begin{equation*}
R^{-2}\int_{\mathcal A_R}|A|^2
\le C^2C_0R^{q-2}\bigl(1+\varphi(R/2)\bigr)^{-2\alpha}.
\end{equation*}
Hypothesis (4) supplies a subsequence along which the right side tends to zero, and Theorem \ref{ch05:theorem:quadratic_energy_growth_rigidity} applies.
\end{proof}

\begin{corollary}
\label{ch05:corr:ambient_decay_power_properness}
Under the hypotheses of Proposition \ref{ch05:prop:ambient_decay_properness_rigidity} with $\varphi(R)\gtrsim R^\sigma$ for some $\sigma>0$, the conclusion holds whenever $\alpha>(q-2)/(2\sigma)$, and also at the critical exponent $\alpha=(q-2)/(2\sigma)$ if $|A|(x)=o(r(x)^{-\alpha})$.
\end{corollary}

\begin{proof}
The comparison $\varphi(R/2)\gtrsim R^\sigma$ gives $R^{q-2}(1+\varphi(R/2))^{-2\alpha}\lesssim R^{q-2-2\sigma\alpha}$, whose exponent is negative when $\alpha>(q-2)/(2\sigma)$. At the critical exponent, the little-o hypothesis improves the bound to $o(R^{q-2-2\sigma\alpha})=o(1)$.
\end{proof}

\begin{proposition}
\label{ch05:prop:higher_power_absorption_family}
Let $M^n\looparrowright\mathbb R^{n+1}$, $n\ge2$, be a smooth two-sided stable minimal immersion, put $h=|A|$, let $\Psi$ be compactly supported Lipschitz, and let $2\le q<2+\sqrt{2/n}$. Then
\begin{equation*}
\int_M\Psi^2h^{2q}\,dV_g
\le C_q\int_Mh^{2q-2}|\nabla\Psi|^2\,dV_g,
\end{equation*}
where, with $\kappa_q=\frac2n-(q-2)^2>0$ and $s=\sqrt{2/n}$, the constants are
\begin{equation*}
C_{I,q}=\frac{\bigl[(q-2)+s\bigr]^2}{\kappa_q^2}=\frac1{(2+s-q)^2},
\end{equation*}
\begin{equation*}
C_q=(q-1)^2C_{I,q}+2(q-1)\sqrt{C_{I,q}}+1
=\left(\frac{1+s}{2+s-q}\right)^2.
\end{equation*}
For $q=2$, Theorem \ref{ch05:theorem:sharp_cutoff_absorption} applies.
\end{proposition}

\begin{proof}
Test stability with $\varphi=h^{q-1}\Psi$ and multiply the Simons identity $\frac12\Delta h^2=|\nabla A|^2-h^4$, combined with the improved Kato inequality, by $h^{2q-4}\Psi^2$. The stability test is admissible without smoothing $h$ at its zero set: $h$ is locally Lipschitz and, since $q-1\ge1$, the inequality $|a^{q-1}-b^{q-1}|\le(q-1)\max(a,b)^{q-2}|a-b|$ for $a,b\ge0$ shows that $h^{q-1}\Psi$ is again compactly supported Lipschitz. For the Simons step, use the smooth weight $(h^2+\delta^2)^{q-2}\Psi^2$ and then let $\delta\downarrow0$. On the compact support, the weight and every derivative term have $\delta$-independent integrable majorants; their pointwise limits give exactly the two displayed inequalities, and no smoothness of $h$ at $\{h=0\}$ is needed. Writing $I_q=\int\Psi^2h^{2q-4}|\nabla h|^2$, $J_q=\int\Psi h^{2q-3}\langle\nabla h,\nabla\Psi\rangle$, $D_q=\int h^{2q-2}|\nabla\Psi|^2$, the two tests yield
\begin{equation*}
Q_q\le(q-1)^2I_q+2(q-1)J_q+D_q,
\qquad
Q_q\ge(2q-3+\tfrac2n)I_q+2J_q .
\end{equation*}
Eliminating $Q_q$ gives $\kappa_qI_q\le2(q-2)\sqrt{I_qD_q}+D_q$, hence $I_q\le C_{I,q}D_q$, and substituting back proves the claim.
\end{proof}

\begin{corollary}
\label{ch05:corr:power_family_rigidity}
Under the same geometric assumptions on a connected complete $M$:
\begin{enumerate}
\item If $|A|\in L^p(M)$ for some $2\le p<2+2\sqrt{2/n}$, then $A\equiv0$; no volume-growth hypothesis is needed. The case $p=2$ is Theorem \ref{ch05:corollary:finite_energy_rigidity}.
\item If $|A|\in L^p(M)$ for some $p>2$ and $\operatorname{Vol}(B_{R_j})\le C_0R_j^{q_v}$ along a sequence, and there is $q\in[2,2+\sqrt{2/n})$ with $2q-2\le p$ and $q_v\le 2p/(p-2q+2)$, then $A\equiv0$. The case $q=2$ is Theorem \ref{ch05:theorem:moment_volume_rigidity}; for $q>2$ the volume condition is strictly weaker.
\item If $\operatorname{Vol}(B_{R_j})\le C_0R_j^{q_v}$ along a sequence and $|A|(x)\le C(1+d(x))^{-\alpha}$ with $\alpha>(q_v-2)/(2+2\sqrt{2/n})$, then $A\equiv0$.
\item Suppose $\operatorname{Vol}(B_{R_j})\le C_0R_j^{q_v}$ along a sequence with $q_v>2$, and let $q_{\max}=2+\sqrt{2/n}$, $\alpha_*=(q_v-2)/(2+2\sqrt{2/n})$, and $\beta_0=1/(1+\sqrt{2/n})$. The endpoint $\alpha=\alpha_*$ is attained in either of the following quantitative forms: (i) there is $\beta>\beta_0$ such that, for all sufficiently large $d(x)$, we have
\[
|A|(x)\le C(1+d(x))^{-\alpha_*}\bigl(\log(1+d(x))\bigr)^{-\beta};
\]
or (ii) $|A|(x)=o\!\left((1+d(x))^{-\alpha_*}(\log(1+d(x)))^{-\beta_0}\right)$ as $d(x)\to\infty$. Any faster tail is included. In particular, the rates $\exp[-c(\log(1+d))^\kappa]$ with $c,\kappa>0$ are included.
\end{enumerate}
\end{corollary}

\begin{proof}
With the single-layer cutoff $\eta_{R/2}$ of Theorem \ref{ch05:theorem:quadratic_energy_growth_rigidity}, $D_q(\eta_{R/2})\le4C^2R^{-2}\int_{\mathcal A_R}h^{2q-2}$. In (1), $2q-2=p$ and the right side is at most $4C^2R^{-2}\tau_p(R/2)^p\to0$. In (2), H\"older gives the bound $C\tau_p(R/2)^{2q-2}R_j^{q_v(1-(2q-2)/p)-2}\to0$; at the critical equality the exponent vanishes and $\tau_p(R_j/2)\to0$ gives the same limit. In (3), the pointwise bound gives $CR^{q_v-2-(2q-2)\alpha}\to0$ for some admissible $q$. In all cases of (4), put $A_0=2+2\sqrt{2/n}$ and $q_R=q_{\max}-1/\log R$. The closed form gives $C_{q_R}=(1+\sqrt{2/n})^2(\log R)^2$, while $R^{2\alpha_*/\log R}=e^{2\alpha_*}$. In case (i), we obtain
\[
C_{q_R}D_{q_R}\le C(\log R)^{2-A_0\beta+o(1)}\longrightarrow0,
\]
because $A_0\beta_0=2$ and $\beta>\beta_0$. In case (ii), writing $\eta(R)=\sup_{d\ge R}|A|(1+d)^{\alpha_*}(\log(1+d))^{\beta_0}\to0$, we obtain
\[
C_{q_R}D_{q_R}\le C(\log R)^2\eta(R/2)^{A_0-2/\log R}\longrightarrow0,
\]
since $A_0-2/\log R\to A_0>0$. Proposition \ref{ch05:prop:higher_power_absorption_family} and Fatou's lemma yield $\int h^{2q}=0$ in (1)--(3); in (4), $q_R\to q_{\max}$, and hence $h^{2q_R}\to h^{2q_{\max}}$ pointwise and Fatou again yields $h\equiv0$.
\end{proof}

\begin{proof}[Proof of Theorem \ref{ch05:corollary:pointwise_decay_volume_rigidity}]
The strengthened strict threshold and the quantitative endpoint forms are Corollary \ref{ch05:corr:power_family_rigidity}(3) and (4), respectively. It remains to verify the critical little-o statement at $\alpha=(q-2)/2$, which is the case $q=2$ of the annular argument.
On $\mathcal A_{R_j}$ we have $d\ge R_j/2$. The pointwise hypothesis therefore yields
\begin{equation}
R_j^{-2}\int_{\mathcal A_{R_j}}h^2\,dV_g
\le CR_j^{q-2-2\alpha}.
\end{equation}
If $\alpha>(q-2)/2$, the exponent is negative. If $\alpha=(q-2)/2$, then $h^2=o(d^{-2\alpha})$ improves the right side to $o(R_j^{q-2-2\alpha})=o(1)$. Theorem \ref{ch05:theorem:quadratic_energy_growth_rigidity} applies in both cases. The Euclidean-volume statement follows by setting $q=n$.
\end{proof}

\begin{corollary}
\label{ch05:corr:scalar_curvature_power_family}
Under the same geometric assumptions on a connected complete $M$, if $R_g\in L^r(M)$ for some $1\le r<1+\sqrt{2/n}$, then $A\equiv0$, with no volume-growth hypothesis.
\end{corollary}

\begin{proof}
Minimality and the Gauss equation give $R_g=-|A|^2$; consequently, $R_g\in L^r(M)$ is exactly $|A|\in L^{2r}(M)$ with $2r\in[2,2+2\sqrt{2/n})$, and Corollary \ref{ch05:corr:power_family_rigidity}(1) applies.
\end{proof}

\begin{corollary}
\label{ch05:corr:endpoint_moment_volume_closure}
Under the same geometric assumptions on a connected complete $M$, put $s=\sqrt{2/n}$, $q_{\max}=2+s$, and $p_*=2q_{\max}-2=2+2s$.
\begin{enumerate}
\item If $|A|\in L^{p_*}(M)$ and $\operatorname{Vol}(B_{R_j})\le C_0R_j^{q_v}$ along a sequence for some finite $q_v>0$, then $A\equiv0$. Equivalently, $R_g\in L^{1+\sqrt{2/n}}(M)$ together with any such polynomial volume bound suffices.
\item For fixed $p>p_*$, the admissible volume exponents in Corollary \ref{ch05:corr:power_family_rigidity}(2) are exactly $q_v<2p/(p-p_*)$, and the endpoint value $q_v=2p/(p-p_*)$ is not attained by any admissible $q$. Under Euclidean volume growth $q_v=n$ and $n\ge3$, item (2) of that corollary covers $p_*<p<np_*/(n-2)$; for $n=2$ it covers every $p>p_*$.
\end{enumerate}
\end{corollary}

\begin{proof}
(1) Choose $0<\delta<\min\{s,p_*/q_v\}$ and set $q=q_{\max}-\delta$. Then $2\le q<q_{\max}$, $2q-2<p_*$, and
\begin{equation*}
q_v<\frac{p_*}{\delta}=\frac{2p_*}{p_*-2q+2},
\end{equation*}
so Corollary \ref{ch05:corr:power_family_rigidity}(2) applies with $p=p_*$. If $p_*/q_v<s$, the choice $\delta=p_*/q_v$ gives the critical equality $q_v=2p_*/(p_*-2q+2)$ with $q<q_{\max}$, which the same item permits. The scalar-curvature form follows from $R_g=-|A|^2$.

(2) For $2\le q<q_{\max}$ with $2q-2\le p$, the exponent $2p/(p-2q+2)$ is strictly increasing in $q$ and tends to $2p/(p-p_*)$ as $q\uparrow q_{\max}$. Hence every $q_v<2p/(p-p_*)$ satisfies $q_v<2p/(p-2q+2)$ for some admissible $q$, while $q_v=2p/(p-p_*)$ satisfies $q_v>2p/(p-2q+2)$ for every admissible $q$. With $q_v=n$, the inequality $n<2p/(p-p_*)$ is equivalent to $(n-2)p<np_*$; for $n\ge3$ this is $p<np_*/(n-2)$, and for $n=2$ it holds for every $p>p_*$.
\end{proof}

\begin{proposition}
\label{ch05:prop:pointwise_global_volume_alternative}
Under the same geometric assumptions on a connected complete $M$, suppose $\operatorname{Vol}(B_R)\le C_0R^{q_v}$ for all sufficiently large $R$ with $q_v>2$, and suppose $|A|(x)\le C(1+d(x))^{-\alpha}$ with $\alpha>(q_v-2)/(2+2\sqrt{2/n})$. Then there exist $p$ and $q$ for which $|A|\in L^p(M)$ and the hypotheses of Corollary \ref{ch05:corr:power_family_rigidity}(2) hold; in particular $A\equiv0$. The same conclusion holds when the volume bound is given only along a sequence with $\rho:=\sup_jR_{j+1}/R_j<\infty$, since then $\operatorname{Vol}(B_R)\le C_0\rho^{q_v}R^{q_v}$ for all large $R$ by monotonicity.
\end{proposition}

\begin{proof}
Choose $q\in[2,2+\sqrt{2/n})$ so that $a:=2q-2$ satisfies $a\alpha>q_v-2$; this is exactly the strict threshold. Set $U=q_va/(q_v-2)$. Then $U>a$ because $q_v/(q_v-2)>1$, $U>2$ because $a\ge2$, and $U>q_v/\alpha$ because $a\alpha>q_v-2$. Choose $p$ with $\max\{a,2,q_v/\alpha\}<p<U$. Then $2q-2=a<p$, and $p<U$ gives $q_v(p-a)<2p$, hence $q_v<2p/(p-2q+2)$. Moreover $p\alpha>q_v$, and therefore the Stieltjes volume lemma (Lemma \ref{ch05:lemma:stieltjes_volume_weight}) applied with $f(r)=(1+r)^{-p\alpha}$ and $V(r)\le C_0R^{q_v}$ yields
\begin{equation*}
\int_M|A|^p\,dV_g
\le C^p\int_M(1+d)^{-p\alpha}\,dV_g
=C^p\int_0^\infty(1+r)^{-p\alpha}\,dV(r)<\infty,
\end{equation*}
because $f(R)V(R)\to0$ and $(-f')V\in L^1(0,\infty)$ precisely when $p\alpha>q_v$. Corollary \ref{ch05:corr:power_family_rigidity}(2) applies.
\end{proof}

\begin{corollary}
\label{ch05:corr:ssy_closed_form_constant}
For every nonnegative $\phi\in C_c^1(M)$ and every $2\le q<2+\sqrt{2/n}$, we have
\begin{equation*}
\int_Mh^{2q}\phi^{2q}
\le\left[\frac{q(1+s)}{2+s-q}\right]^{2q}\int_M|\nabla\phi|^{2q},
\qquad s=\sqrt{\frac2n},\quad h=|A| .
\end{equation*}
At $q=2$ the constant reads $(2+\sqrt{2n})^4$.
\end{corollary}

\begin{proof}
Take $\Psi=\phi^q$ in Proposition \ref{ch05:prop:higher_power_absorption_family}. Then $|\nabla\Psi|^2=q^2\phi^{2q-2}|\nabla\phi|^2$, and H\"older with exponents $q/(q-1)$ and $q$ gives
\begin{equation*}
D_q=q^2\int_Mh^{2q-2}\phi^{2q-2}|\nabla\phi|^2
\le q^2\Bigl(\int_Mh^{2q}\phi^{2q}\Bigr)^{(q-1)/q}
\Bigl(\int_M|\nabla\phi|^{2q}\Bigr)^{1/q}.
\end{equation*}
Writing $X=\int_Mh^{2q}\phi^{2q}$ and $Y=\int_M|\nabla\phi|^{2q}$, the proposition yields $X\le C_qq^2X^{(q-1)/q}Y^{1/q}$. If $X>0$, dividing by $X^{(q-1)/q}$ and raising to the power $q$ gives $X\le(C_qq^2)^qY$; if $X=0$, the estimate is immediate. The closed form $C_q=((1+s)/(2+s-q))^2$ gives the stated constant.
\end{proof}

\subsection{Weighted Green Identity and Rigidity}

Let $w>0$ be smooth and let $\Psi$ be compactly supported Lipschitz. Define
\begin{equation*}
Q=\int_Mw\Psi^2|A|^4,\qquad
G=\int_Mw\Psi^2|\nabla A|^2,\qquad
W=\frac12\int_M\Psi^2|A|^2\Delta w.
\end{equation*}
The two Green cutoff terms are
\begin{equation}
\label{ch05:equation:weighted_green_error}
\mathcal E_\Psi
=\int_Mw\Psi\langle\nabla\Psi,\nabla|A|^2\rangle
-\int_M|A|^2\Psi\langle\nabla\Psi,\nabla w\rangle.
\end{equation}

\begin{proposition}
\label{ch05:proposition:weighted_green_exact}
With the above notation, we obtain
\begin{equation}
\label{ch05:equation:weighted_green_exact}
G=Q+W-\mathcal E_\Psi.
\end{equation}
\end{proposition}

\begin{proof}
Multiplying Simons' identity by $w\Psi^2$ and integrating by parts yields
\begin{equation*}
G-Q=-\int_Mw\Psi\langle\nabla\Psi,\nabla|A|^2\rangle
-\frac12\int_M\Psi^2\langle\nabla w,\nabla|A|^2\rangle.
\end{equation*}
After integration by parts, the last term satisfies
\begin{equation*}
\frac12\int_M\Psi^2\langle\nabla w,\nabla|A|^2\rangle
=-W-\int_M|A|^2\Psi\langle\nabla\Psi,\nabla w\rangle.
\end{equation*}
Thus $G-Q=W-\mathcal E_\Psi$, which proves the identity. The two terms in $\mathcal E_\Psi$ have different origins and opposite signs; neither is discarded without an estimate.
\end{proof}

\begin{proof}[Proof of Theorem \ref{ch05:theorem:weighted_tail_rigidity}]
Write $h=|A|$ and define the localized energies
\begin{equation}
Q_R=\int_Mw\Psi_R^2h^4,\qquad
G_R=\int_Mw\Psi_R^2|\nabla A|^2,\qquad
K_R=\int_Mw\Psi_R^2|\nabla h|^2,
\end{equation}
together with
\begin{equation}
W_R=\frac12\int_M\Psi_R^2h^2\Delta w .
\end{equation}
Because $\Psi_R$ has compact support and $A,w$ are smooth, all these integrals are finite. The function $\sqrt w\,\Psi_Rh$ is compactly supported Lipschitz and is therefore admissible for stability after local mollification.

We first expand the stability test exactly. The product rule yields
\begin{equation}
\nabla(\sqrt w\,\Psi_Rh)
=\sqrt w\,\Psi_R\nabla h
+h\nabla(\sqrt w\,\Psi_R).
\end{equation}
Consequently, we obtain
\begin{equation}
\begin{aligned}
|\nabla(\sqrt w\,\Psi_Rh)|^2
={}&w\Psi_R^2|\nabla h|^2
+h^2|\nabla(\sqrt w\,\Psi_R)|^2\\
&+2h\sqrt w\,\Psi_R
\langle\nabla h,\nabla(\sqrt w\,\Psi_R)\rangle .
\end{aligned}
\end{equation}
For scalar $a,b\in\mathbb R$, we use the elementary inequality
\begin{equation}
2ab\le\eta a^2+\eta^{-1}b^2
\qquad(\eta>0).
\end{equation}
For the mixed term, this yields
\begin{equation}
\begin{aligned}
&2h\sqrt w\,\Psi_R
\langle\nabla h,\nabla(\sqrt w\,\Psi_R)\rangle\\
&\qquad\le \eta w\Psi_R^2|\nabla h|^2
+\eta^{-1}h^2|\nabla(\sqrt w\,\Psi_R)|^2 .
\end{aligned}
\end{equation}
Integrating the resulting inequality and using stability therefore produce
\begin{equation}
Q_R\le(1+\eta)K_R+(1+\eta^{-1})D_R .
\end{equation}
The improved Kato inequality yields $K_R\le n(n+2)^{-1}G_R$. Hence
\begin{equation}
\label{ch05:eq:weighted_absorption_revised}
Q_R\le(1+\eta)\frac n{n+2}G_R+(1+\eta^{-1})D_R .
\end{equation}
Fix $0<\eta<2/n$ and define
\begin{equation}
a=(1+\eta)\frac n{n+2},
\qquad 1-a=\frac{2-\eta n}{n+2}>0 .
\end{equation}
The constant $a$ is independent of $R$.

Next, we insert the exact Green identity. Proposition \ref{ch05:proposition:weighted_green_exact} yields
\begin{equation}
G_R=Q_R+W_R-\mathcal E_R .
\end{equation}
Superharmonicity of $w$ implies $W_R\le0$, and therefore
\begin{equation}
G_R\le Q_R+|\mathcal E_R| .
\end{equation}
Substitution into \eqref{ch05:eq:weighted_absorption_revised} yields
\begin{equation}
Q_R\le aQ_R+a|\mathcal E_R|+(1+\eta^{-1})D_R ,
\end{equation}
or, equivalently, we have
\begin{equation}
\label{ch05:eq:weighted_explicit_gap}
0\le(1-a)Q_R
\le a|\mathcal E_R|+(1+\eta^{-1})D_R .
\end{equation}
This inequality uses the signed Green identity before any error is discarded; in particular, no sign is assigned to $\mathcal E_R$.

Finally, we remove the cutoff and deduce flatness. The liminf hypothesis supplies $R_j\to\infty$ for which the right side of \eqref{ch05:eq:weighted_explicit_gap} tends to zero. As $1-a>0$, it follows that $Q_{R_j}\to0$. Meanwhile, we have
\begin{equation}
w\Psi_{R_j}^2h^4\longrightarrow wh^4
\qquad\text{pointwise}.
\end{equation}
Fatou's lemma consequently yields
\begin{equation}
0\le\int_Mwh^4
\le\liminf_{j\to\infty}Q_{R_j}=0 .
\end{equation}
Positivity of $w$ implies $h=0$ everywhere. Thus $A\equiv0$, and when $M$ is connected and complete, total geodesy identifies $F(M)$ with an affine hyperplane.
\end{proof}

\begin{remark}
\label{ch05:remark:weighted_moment_open_question}
It is natural to ask when the three finite moments
\begin{equation}
\int_Mw|A|^2<\infty,\qquad
\int_Mw|\nabla|A||^2<\infty,\qquad
\int_Mw^{-1}|\nabla w|^2|A|^2<\infty
\label{ch05:equation:weighted_moment_package}
\end{equation}
imply the two tail hypotheses of Theorem \ref{ch05:theorem:weighted_tail_rigidity}. The weighted rigidity theorem itself is independent of this implication and is proved above directly from its stated tail assumptions.
\end{remark}

\begin{proposition}
\label{ch05:proposition:weighted_tail_structure}
Let $(M,d)$ be a complete Riemannian manifold, let $h\ge0$ be continuous, let $w>0$ be smooth, and let $\Psi_R$ be any compactly supported Lipschitz functions with $\Psi_R\to1$ pointwise. Put $u_R:=\sqrt w\,\Psi_R$ and
\begin{equation*}
D_R:=\int_Mh^2|\nabla u_R|^2 .
\end{equation*}
If $D_{R_j}\to0$ along a subsequence, then $w$ is constant on each connected component of $\{h>0\}$, and in particular
\begin{equation*}
\int_Mh^2|\nabla\sqrt w|^2=0 .
\end{equation*}
Moreover, if $\Psi_R\equiv1$ on $\{d<R\}$, then for every $R$, we obtain
\begin{equation*}
D_R\ \ge\ \int_{\{d<R\}}h^2|\nabla\sqrt w|^2 ,
\end{equation*}
and the right-hand side increases monotonically to $\int_Mh^2|\nabla\sqrt w|^2$.
\end{proposition}

\begin{proof}
For the inner-plateau statement, $\nabla(\sqrt w\,\Psi_R)=\nabla\sqrt w$ on $\{d<R\}$, and restricting the nonnegative integral gives the inequality; monotone convergence gives the limit statement.

For the general statement, fix a coordinate ball $K\subset\subset\{h>0\}$ and put $\delta:=\inf_Kh>0$. Then $\int_K|\nabla u_{R_j}|^2\le\delta^{-2}D_{R_j}\to0$. For $t>0$ set $v_R:=\max(\min(u_R,t),-t)$, so that $|\nabla v_R|\le|\nabla u_R|$ a.e., $|v_R|\le t$, and $v_R\to\min(\sqrt w,t)$ pointwise. The Poincar\'e inequality on $K$ gives
\begin{equation*}
\int_K|v_{R_j}-(v_{R_j})_K|^2\le C_K\int_K|\nabla v_{R_j}|^2\longrightarrow0 .
\end{equation*}
By dominated convergence, $v_{R_j}\to\min(\sqrt w,t)$ in $L^2(K)$ and $(v_{R_j})_K\to(\min(\sqrt w,t))_K$. Hence $\min(\sqrt w,t)$ equals its mean a.e. on $K$, and it is therefore constant there; letting $t\to\infty$ shows that $w$ is constant on $K$. Since $K$ was arbitrary, $w$ is locally constant on $\{h>0\}$, hence constant on each component. Finally, $\nabla\sqrt w=0$ on $\{h>0\}$, while $h^2|\nabla\sqrt w|^2=0$ on $\{h=0\}$, which proves $\int_Mh^2|\nabla\sqrt w|^2=0$.
\end{proof}

\section{Conditional Double-Layer Green-Weighted Closure in Dimension Six}
\label{ch05:sec:double_layer_green_rigidity}

In this section, we isolate the analytic property needed by the double-layer method in the critical dimension. The property is part of the theorem's hypotheses; no finiteness, coercivity, or boundary-sign assertion is imported from another proof.

The exponent governing the critical measure can be derived before introducing any cutoff. On $\mathbb R^n$, $n\ge3$, let $G=c_nr^{2-n}$ be the radial Green function and define
\begin{equation*}
J(t)=\int_{\{G=t\}}|\nabla G|^3\,dA .
\end{equation*}
Since $|\nabla G|=(n-2)G/r$, a sphere of radius $r$ has area $|\mathbb S^{n-1}|r^{n-1}$, and hence
\begin{equation*}
J(t)=(n-2)^3|\mathbb S^{n-1}|G^3r^{n-4}.
\end{equation*}
Using $r=(G/c_n)^{-1/(n-2)}$, we obtain
\begin{equation*}
J(t)=C_nt^{\sigma_c},
\qquad
\sigma_c=\frac{2n-2}{n-2}=2+\frac2{n-2}.
\end{equation*}
Consequently, the Euclidean moment near $t=0$ satisfies
\begin{equation*}
\int_0^{t_0}J(t)t^{-\sigma-1}\,dt
=C_n\int_0^{t_0}t^{\sigma_c-\sigma-1}\,dt .
\end{equation*}
It is finite for $\sigma<\sigma_c$ and diverges logarithmically at $\sigma=\sigma_c$. In dimension six, $\sigma_c=5/2$.

The exponential cutoff regularizes precisely this logarithmic borderline. With
\begin{equation*}
s=\log(t_0/G),
\qquad d\mu_{\sigma}=|\nabla G|^4G^{-\sigma-1}\,dV_g,
\end{equation*}
direct substitution yields
\begin{equation*}
e^{-\varepsilon s}\,d\mu_{\sigma_c}
=t_0^{-\varepsilon}\,d\mu_{\sigma_c-\varepsilon}.
\end{equation*}
Thus the exponential weight moves the critical density into the subcritical range by exactly $\varepsilon$. The outer parameter $\gamma>1$ has a different role: it spaces the two cutoff bands and controls their derivative scales. The critical dimension enters through $\sigma_c$ and its interaction with $e^{-\varepsilon s}$, not through $\gamma$ alone.

\begin{definition}
\label{ch05:defn:critical_green_quantities}
Let $M^6\looparrowright\mathbb R^7$ be complete, connected, two-sided and stable. Fix $o\in M$, and let $G$ be the minimal positive Green function of $-\Delta$ with unit pole at $o$. For a fixed $t_0>0$, put
\begin{equation*}
s=\log(t_0/G),\qquad
D=-\partial_s,\qquad
d\mu=|\nabla G|^4G^{-7/2}\,dV_g,
\end{equation*}
and
\begin{equation*}
\begin{aligned}
\rho&=\frac{|A|^2G^2}{|\nabla G|^2},\qquad
E_1=\int\rho\,d\mu=\int|A|^2|\nabla G|^2G^{-3/2}\,dV_g,\\
E_2&=\int\rho^2\,d\mu=\int|A|^4G^{1/2}\,dV_g .
\end{aligned}
\end{equation*}
For $\sigma\in\mathbb R$, define
\begin{equation*}
d\mu_\sigma=|\nabla G|^4G^{-\sigma-1}\,dV_g,
\qquad
M_\sigma=\int_{\{G<t_0\}}d\mu_\sigma.
\end{equation*}
On $\{|\nabla G|>0\}$, set $\nu=\nabla G/|\nabla G|$ and
\begin{equation*}
Z_\sigma=\frac{G}{|\nabla G|^2}\nabla^2G
-\frac{\sigma}{10}(6\nu\otimes\nu-g).
\end{equation*}
On $\{|A|>0\}$, set $\widehat A=A/|A|$, and let $\widehat A\nu$ be the tangent vector obtained by applying the self-adjoint endomorphism $\widehat A$ to $\nu$. Thus
\begin{equation*}
|\widehat A\nu|^2=\langle\widehat A^{\,2},\nu\otimes\nu\rangle
=\sum_i\widehat\lambda_i^2\nu_i^2 ,
\end{equation*}
where $\widehat\lambda_i$ are the eigenvalues of $\widehat A$. Divided tensor expressions are interpreted through their undivided densities:
\begin{equation*}
\rho\,d\mu=|A|^2|\nabla G|^2G^{-3/2}\,dV_g,
\qquad
\rho^2\,d\mu=|A|^4G^{1/2}\,dV_g .
\end{equation*}
Integrals over $M$ are understood on $M\setminus\{o\}$. When $A$ is not identically zero, real analyticity makes its zero set a null set; the critical set of $G$ is handled by local Lipschitz approximation.
\end{definition}

\begin{definition}
\label{ch05:defn:green_closure_property}
With the notation of Definition \ref{ch05:defn:critical_green_quantities}, we say that $M$ has the \emph{Green-closure property} at $o$ if the following four conditions hold.
\begin{enumerate}[(i)]
\item Every finite slab $\{a\le G\le b\}$ with $0<a<b<\infty$ has compact closure away from $o$, and
\begin{equation*}
E_1<\infty .
\end{equation*}
Neither $E_2<\infty$ nor finiteness of the subcritical moments $M_\sigma$ is assumed.
\item There are $\kappa>0$ and $C>0$ such that every compactly supported smooth scalar function $\psi(s)$ satisfies
\begin{equation*}
\begin{aligned}
\kappa\int(\rho+\rho^2)\psi^2\,d\mu
\le{}&\frac12\int\bigl[D^2(\psi^2)-D(\psi^2)\bigr]\,d\mu\\
&+C\int\rho\bigl(|\psi D\psi|+|D\psi|^2+|\psi D^2\psi|\bigr)\,d\mu .
\end{aligned}
\end{equation*}
\item For $F_2=|Z_{5/2}|^2-\rho|\widehat A\nu|^2$ and every compactly supported smooth weight $v$, we assume that
\begin{equation*}
\int F_2v\,d\mu=\frac12\int(D^2v-Dv)\,d\mu .
\end{equation*}
\item The function $F_2$ satisfies
\begin{equation*}
|F_2|\in L^1(\mu),
\qquad \int_MF_2\,d\mu\le0 .
\end{equation*}
\end{enumerate}
\end{definition}

\begin{proposition}
\label{ch05:prop:green_subcritical_integrability}
If $0<\varepsilon<1$ and $M_{5/2-\varepsilon}<\infty$, then we have
\begin{equation*}
\int_{\{s\ge0\}}e^{-\varepsilon s}\,d\mu
=t_0^{-\varepsilon}M_{5/2-\varepsilon}<\infty .
\end{equation*}
\end{proposition}

\begin{proof}
Since $s=\log(t_0/G)$, we have $e^{-\varepsilon s}=t_0^{-\varepsilon}G^\varepsilon$. Therefore
\begin{equation*}
e^{-\varepsilon s}\,d\mu
=t_0^{-\varepsilon}|\nabla G|^4G^{\varepsilon-7/2}\,dV_g
=t_0^{-\varepsilon}\,d\mu_{5/2-\varepsilon}.
\end{equation*}
The region $\{s\ge0\}$ agrees with $\{G<t_0\}$ up to the single level $\{G=t_0\}$, which has measure zero. The displayed identity and the assumed finiteness of $M_{5/2-\varepsilon}$ complete the proof.
\end{proof}

\begin{definition}
\label{ch05:defn:two_transition_critical_cutoff}
Choose a smooth nondecreasing $\vartheta$ with $\vartheta(t)=0$ for $t\le0$ and $\vartheta(t)=1$ for $t\ge1$. For $R>2^{1/(\gamma-1)}$ and $\gamma>1$, define
\begin{equation*}
\zeta_R(s)=
\begin{cases}
1,&s\le R,\\
1-\dfrac12\vartheta\!\left(\dfrac{s-R}{R}\right),&R<s<2R,\\[4pt]
\dfrac12\vartheta\!\left(\dfrac{R^\gamma-s}{R^\gamma-2R}\right),&2R\le s<R^\gamma,\\[4pt]
0,&s\ge R^\gamma.
\end{cases}
\end{equation*}
For $T>0$, define $\theta_T(s)=\vartheta(1+s/T)$ for $s\le0$ and $\theta_T(s)=1$ for $s\ge0$. Thus $\theta_T=0$ for $s\le-T$, $\theta_T=1$ for $s\ge0$, and the pole-side transition occupies $-T<s<0$.
\end{definition}

On $R<s<2R$ and $2R<s<R^\gamma$, respectively, direct differentiation yields
\begin{equation*}
D\zeta_R=\frac{1}{2R}\vartheta'\!\left(\frac{s-R}{R}\right),
\qquad
D^2\zeta_R=-\frac{1}{2R^2}\vartheta''\!\left(\frac{s-R}{R}\right),
\end{equation*}
and
\begin{equation*}
D\zeta_R=\frac{1}{2(R^\gamma-2R)}
\vartheta'\!\left(\frac{R^\gamma-s}{R^\gamma-2R}\right),
\qquad
D^2\zeta_R=\frac{1}{2(R^\gamma-2R)^2}
\vartheta''\!\left(\frac{R^\gamma-s}{R^\gamma-2R}\right).
\end{equation*}
The product rule yields
\begin{equation*}
D(\zeta_R^2)=2\zeta_R D\zeta_R,
\qquad
D^2(\zeta_R^2)=2(D\zeta_R)^2+2\zeta_R D^2\zeta_R.
\end{equation*}
Thus the first derivatives are bounded by $C/R$ and $C/R^\gamma$, while the second derivatives are bounded by $C/R^2$ and $C/R^{2\gamma}$. At the joining radii the values are $1,1/2,0$, and there is no product-cutoff degeneracy.

\begin{theorem}
\label{ch05:theorem:green_closure_rigidity_6}
Let $M^6\looparrowright\mathbb R^7$ be complete, connected, two-sided and stable. If $M$ has the Green-closure property at some point $o\in M$, then $A\equiv0$, and the image of $M$ is an affine hyperplane. In particular, the proof yields $E_1=E_2=0$, and finiteness of $E_2$ is a conclusion rather than a hypothesis.
\end{theorem}

\begin{remark}
The theorem isolates the analytic property required by our cutoff method. The proof below establishes the three ordered limits independently. An unconditional six-dimensional application requires a separate proof of the Green-closure property.
\end{remark}

\begin{proof}
If $A\equiv0$, there is nothing to prove. We therefore assume that $A$ is not identically zero. The Green-closure property yields $E_1<\infty$, the coercive and weighted $F_2$ identities, and the required boundary sign. Finiteness of $E_2$ is not assumed.

Before introducing the cutoffs, we record the normal-direction curvature estimate. With $|\widehat A\nu|^2=\langle\widehat A^{\,2},\nu\otimes\nu\rangle$, trace-freeness and $|\widehat A|=1$ imply
\begin{equation}
\widehat\lambda_i^2
=\Bigl(\sum_{j\ne i}\widehat\lambda_j\Bigr)^2
\le5\sum_{j\ne i}\widehat\lambda_j^2
=5(1-\widehat\lambda_i^2),
\end{equation}
and therefore $0\le|\widehat A\nu|^2\le5/6$. Consequently, we obtain
\begin{equation}
|F_2|\le |Z_{5/2}|^2+\frac56\rho .
\end{equation}
The same $F_2$ is used in the weighted identity, the dominated-convergence steps, and the nonpositive boundary sign.

We first construct the three-scale weight.
Choose $\lambda\in C^\infty(\mathbb R)$ nondecreasing with $\lambda(s)=0$ for $s\le0$ and $\lambda(s)=s$ for $s\ge1$. We may also choose $\lambda$ so that $\lambda'$ and $\lambda''$ are bounded, $\lambda''$ is supported in $[0,1]$, and $|\lambda'|+|\lambda''|\le C_\lambda$. Moreover, $\lambda'=0$ for $s\le0$ and $\lambda'=1$ for $s\ge1$. For $T>0$, sufficiently large $R$, and $0<\varepsilon<1$, define
\begin{equation*}
Z_{T,R}=\theta_T\zeta_R,\qquad
w_\varepsilon=e^{-\varepsilon\lambda/2},\qquad
\psi_{T,R,\varepsilon}=Z_{T,R}w_\varepsilon .
\end{equation*}
On the outer bands $s>R>0$ we have $\theta_T=1$, and on the pole-side band $-T<s<0$ we have $\zeta_R=1$ and $\lambda=0$. Thus the pole-side and outer cutoff transitions act on disjoint regions, while the exponential weight remains active and will be estimated separately. Since $\zeta_R$ is continuous at $R,2R,R^\gamma$ and $\theta_T$ is smooth, $\psi_{T,R,\varepsilon}$ is compactly supported and smooth in $s$; composition with $G$ therefore yields an admissible test function for condition (ii) of Definition \ref{ch05:defn:green_closure_property}.

Since $D=-\partial_s$, direct differentiation yields
\begin{equation*}
Dw_\varepsilon=\frac\varepsilon2\lambda'w_\varepsilon,
\qquad
D^2w_\varepsilon=
\left(-\frac\varepsilon2\lambda''+\frac{\varepsilon^2}{4}(\lambda')^2\right)w_\varepsilon .
\end{equation*}
Consequently, we obtain
\begin{equation*}
D(w_\varepsilon^2)=\varepsilon\lambda'w_\varepsilon^2,
\qquad
D^2(w_\varepsilon^2)=
\left(-\varepsilon\lambda''+\varepsilon^2(\lambda')^2\right)w_\varepsilon^2 .
\end{equation*}
Expanding the product twice yields
\begin{align}
D(\psi_{T,R,\varepsilon}^2)
={}&w_\varepsilon^2\left(D(Z_{T,R}^2)+\varepsilon\lambda'Z_{T,R}^2\right),\\
D^2(\psi_{T,R,\varepsilon}^2)
={}&w_\varepsilon^2\left[D^2(Z_{T,R}^2)
+2\varepsilon\lambda'D(Z_{T,R}^2)
+\left(-\varepsilon\lambda''+\varepsilon^2(\lambda')^2\right)Z_{T,R}^2\right].
\end{align}
Subtracting the first equation from the second, we obtain the exact identity
\begin{equation}
\label{ch05:eq:expanded_critical_weight_derivative}
\begin{aligned}
(D^2-D)(\psi_{T,R,\varepsilon}^2)
=w_\varepsilon^2\bigl[{}&D^2(Z_{T,R}^2)
+(2\varepsilon\lambda'-1)D(Z_{T,R}^2)\\
&+a_\varepsilon(s)Z_{T,R}^2\bigr],
\qquad
a_\varepsilon:=-\varepsilon\lambda''+\varepsilon^2(\lambda')^2-\varepsilon\lambda' .
\end{aligned}
\end{equation}
The cutoff terms are estimated separately according to whether they contain a derivative of $\zeta_R$, a derivative of $\theta_T$, or only the exponential weight.

Next, we compute the cutoff derivatives and separate the two outer error classes.
On $R<s<2R$ and on $2R<s<R^\gamma$, respectively, the definition $D=-\partial_s$ yields
\begin{equation*}
D\zeta_R=\frac{1}{2R}\vartheta'\!\left(\frac{s-R}{R}\right),
\qquad
D^2\zeta_R=-\frac{1}{2R^2}\vartheta''\!\left(\frac{s-R}{R}\right),
\end{equation*}
and
\begin{equation*}
\begin{aligned}
D\zeta_R&=\frac{1}{2(R^\gamma-2R)}
\vartheta'\!\left(\frac{R^\gamma-s}{R^\gamma-2R}\right),\\
D^2\zeta_R&=+\frac{1}{2(R^\gamma-2R)^2}
\vartheta''\!\left(\frac{R^\gamma-s}{R^\gamma-2R}\right).
\end{aligned}
\end{equation*}
Away from these two bands, both derivatives vanish. Since $0\le\zeta_R\le1$, the product rule
\begin{equation*}
D(\zeta_R^2)=2\zeta_RD\zeta_R,
\qquad
D^2(\zeta_R^2)=2(D\zeta_R)^2+2\zeta_RD^2\zeta_R
\end{equation*}
yields
\begin{equation*}
|D(\zeta_R^2)|+|D^2(\zeta_R^2)|
\le C(R^{-1}+R^{-\gamma}+R^{-2}+R^{-2\gamma})
=:C\mathfrak q_R .
\end{equation*}
For $R>1$ and $\gamma>1$, $\mathfrak q_R$ is uniformly bounded and tends to zero as $R\to\infty$.

Apply condition (ii) of Definition \ref{ch05:defn:green_closure_property} to $\psi_{T,R,\varepsilon}$, and then apply condition (iii) with $v=\psi_{T,R,\varepsilon}^2$. Before estimating any derivative term, we obtain the exact inequality
\begin{equation}
\label{ch05:eq:coercivity_after_exact_F2}
\begin{aligned}
&\kappa\int(\rho+\rho^2)\psi_{T,R,\varepsilon}^2\,d\mu\\
&\qquad\le\int F_2\psi_{T,R,\varepsilon}^2\,d\mu
+C\int\rho\bigl(|\psi_{T,R,\varepsilon}D\psi_{T,R,\varepsilon}|
+|D\psi_{T,R,\varepsilon}|^2
+|\psi_{T,R,\varepsilon}D^2\psi_{T,R,\varepsilon}|\bigr)\,d\mu .
\end{aligned}
\end{equation}
Indeed, condition (iii) yields
\begin{equation}
\label{ch05:eq:pure_measure_complete_cancellation}
\frac12\int(D^2-D)(\psi_{T,R,\varepsilon}^2)\,d\mu
-\int F_2\psi_{T,R,\varepsilon}^2\,d\mu=0 .
\end{equation}
Thus every pure-measure derivative term, including the term containing $a_\varepsilon$ in \eqref{ch05:eq:expanded_critical_weight_derivative}, has already been incorporated into $\int F_2\psi_{T,R,\varepsilon}^2\,d\mu$. The expanded expression therefore contains this term exactly once.

It remains to estimate only the error containing $\rho$. Direct differentiation yields
\begin{equation}
\label{ch05:eq:critical_D_psi_product}
D\psi_{T,R,\varepsilon}
=w_\varepsilon\left(DZ_{T,R}+\frac\varepsilon2\lambda'Z_{T,R}\right)
\end{equation}
and
\begin{equation}
\label{ch05:eq:critical_D2_psi_product}
D^2\psi_{T,R,\varepsilon}
=w_\varepsilon\left[D^2Z_{T,R}+\varepsilon\lambda'DZ_{T,R}
+\left(-\frac\varepsilon2\lambda''+\frac{\varepsilon^2}{4}(\lambda')^2\right)Z_{T,R}\right].
\end{equation}
Every term containing $DZ_{T,R}$ or $D^2Z_{T,R}$ is supported where a cutoff derivative acts. On the outer bands $R<s<R^\gamma$, the estimates for $D(\zeta_R^2)$ and $D^2(\zeta_R^2)$, together with $0\le w_\varepsilon\le1$, $0\le Z_{T,R}\le1$, and $|\lambda'|+|\lambda''|\le C_\lambda$, show that all such contributions to the $\rho$-error are bounded by
\begin{equation}
\label{ch05:eq:outer_error_exact_cancellation}
|\mathfrak R_R|
\le C\int_{s>R}\rho\,d\mu .
\end{equation}
Here the fixed $T,\varepsilon$ and the bounded derivative profiles affect only the constant. There is no additional summand $C\mathfrak q_R\int e^{-\varepsilon s}\,d\mu$: the pure-measure terms from which such a summand could arise have already cancelled in \eqref{ch05:eq:pure_measure_complete_cancellation}. Finiteness of $E_1=\int\rho\,d\mu$ and dominated convergence therefore give
\begin{equation}
\int_{s>R}\rho\,d\mu\longrightarrow0 ,
\qquad \mathfrak R_R\longrightarrow0
\qquad(R\to\infty).
\end{equation}
Moreover, $\psi_{T,R,\varepsilon}^2\to\theta_T^2e^{-\varepsilon\lambda}$ pointwise. On the left of \eqref{ch05:eq:coercivity_after_exact_F2}, the integrands are nonnegative, and Fatou's lemma applies without assuming $E_2<\infty$. On the right, $|F_2|\in L^1(\mu)$ permits dominated convergence, while the preceding estimate removes the outer $\rho$-error. After $R\to\infty$ we obtain
\begin{equation}
\label{ch05:eq:after_R_limit}
\kappa\int(\rho+\rho^2)\theta_T^2e^{-\varepsilon\lambda}\,d\mu
\le\int F_2\theta_T^2e^{-\varepsilon\lambda}\,d\mu
+\mathfrak P_T+\mathfrak W_\varepsilon .
\end{equation}
Here $\mathfrak P_T$ collects the remaining $\rho$-terms containing a derivative of $\theta_T$, while $\mathfrak W_\varepsilon$ consists exclusively of the remaining $\rho$-terms in which a derivative falls on $w_\varepsilon$. No pure-measure error is hidden in either symbol.

At the pole side, we show that the error is quadratic in $T^{-1}$.
On $-T<s<0$ we have $\zeta_R=1$ after the first limit and $\lambda(s)=0$. The exact pole-side derivatives are
\begin{equation*}
D\theta_T=-\frac1T\vartheta'\!\left(1+\frac{s}{T}\right),
\qquad
D^2\theta_T=\frac1{T^2}\vartheta''\!\left(1+\frac{s}{T}\right).
\end{equation*}
Thus
\begin{equation*}
|D(\theta_T^2)|\le\frac CT,
\qquad
|D^2(\theta_T^2)|\le\frac C{T^2},
\qquad
|D\theta_T|^2\le\frac C{T^2}.
\end{equation*}
The pure-measure part of $(D^2-D)(\theta_T^2e^{-\varepsilon\lambda})$ has already been converted by the weighted $F_2$ identity in condition (iii) of Definition \ref{ch05:defn:green_closure_property}. Hence every term in $\mathfrak P_T$ contains $\rho$ and at least one pole-side derivative. It follows that
\begin{equation}
\label{ch05:eq:pole_error_exact_bound}
|\mathfrak P_T|
\le C\int_{-T<s<0}\rho
\bigl(|\theta_TD\theta_T|+|D\theta_T|^2+|\theta_TD^2\theta_T|\bigr)d\mu
\le C(T^{-1}+T^{-2})E_1 .
\end{equation}
This estimate does not involve $\mu(\{-T<s<0\})$. Thus the pole-side bound requires only $E_1<\infty$. For every fixed $s<0$, we have $1+s/T\to1$, and continuity of $\vartheta$ at $1$ therefore yields $\theta_T(s)\to1$; for $s\ge0$, $\theta_T(s)=1$ for every $T$. The derivative factors above are supported in $-T<s<0$; hence the same computation also shows why no measure bound on the expanding pole-side region is needed.

Since $\theta_T(s)\to1$ for every fixed $s$, Fatou's lemma on the left and dominated convergence for $F_2$ on the right give, after $T\to\infty$, the inequality
\begin{equation}
\label{ch05:eq:after_T_limit}
\kappa\int(\rho+\rho^2)e^{-\varepsilon\lambda}\,d\mu
\le\int F_2e^{-\varepsilon\lambda}\,d\mu
+\mathfrak W_\varepsilon .
\end{equation}
The order of the two limits is essential: the outer estimate in Step 2 is uniform in $T$, while the pole estimate in \eqref{ch05:eq:pole_error_exact_bound} is independent of $R$ and $\varepsilon$.

We then estimate the remaining exponential error and check the expanded sign.
By construction after \eqref{ch05:eq:pure_measure_complete_cancellation}, $\mathfrak W_\varepsilon$ contains only terms with a factor $\rho$ and a derivative of $w_\varepsilon$. The exact formulas
\begin{equation}
Dw_\varepsilon=\frac\varepsilon2\lambda'w_\varepsilon,
\qquad
D^2w_\varepsilon=
\left(-\frac\varepsilon2\lambda''+\frac{\varepsilon^2}{4}(\lambda')^2\right)w_\varepsilon
\end{equation}
show that every such term has at least one factor $\varepsilon$. Since $|\lambda'|$ and $|\lambda''|$ are bounded and $0<e^{-\varepsilon\lambda}\le1$, Young's inequality therefore yields
\begin{equation}
\label{ch05:eq:exponential_curvature_error}
|\mathfrak W_\varepsilon|
\le C(\varepsilon+\varepsilon^2)E_1
\longrightarrow0
\qquad(\varepsilon\downarrow0).
\end{equation}
There is no separate pure-measure component $\mathfrak W_\varepsilon^{(\mu)}$ on the right of \eqref{ch05:eq:after_T_limit}.

For completeness, the pure-measure coefficient in the fully expanded, pre-cancellation formula is
\begin{equation}
\label{ch05:eq:expanded_pure_measure_coefficient}
\frac12a_\varepsilon(s)e^{-\varepsilon\lambda(s)},
\qquad
a_\varepsilon=-\varepsilon\lambda''+\varepsilon^2(\lambda')^2-\varepsilon\lambda' .
\end{equation}
For $s\le0$ we have $a_\varepsilon=0$. For $s\ge1$ we have $\lambda'=1$ and $\lambda''=0$; consequently, we obtain
\begin{equation}
a_\varepsilon(s)=\varepsilon^2-\varepsilon<0
\qquad(0<\varepsilon<1).
\end{equation}
This records the favorable exterior sign in the expanded expression. It is only an algebraic consistency check: no separate pure-measure error is inserted after condition (iii) has been used, and no subcritical moment is needed for the limiting argument. The actual estimate uses the exact cancellation in \eqref{ch05:eq:pure_measure_complete_cancellation} and the curvature-only bound \eqref{ch05:eq:exponential_curvature_error}. In particular, we have
\begin{equation}
\label{ch05:eq:W_limsup_revised}
\mathfrak W_\varepsilon\longrightarrow0
\qquad(\varepsilon\downarrow0).
\end{equation}

Finally, we use the critical identity to deduce total geodesy.
We now let $\varepsilon\downarrow0$ in \eqref{ch05:eq:after_T_limit}. On the left, the integrand increases pointwise to $\rho+\rho^2$, and Fatou's lemma yields
\begin{equation}
\kappa(E_1+E_2)
\le\liminf_{\varepsilon\downarrow0}
\kappa\int(\rho+\rho^2)e^{-\varepsilon\lambda}\,d\mu .
\end{equation}
On the right, $|F_2|\in L^1(\mu)$ and $0<e^{-\varepsilon\lambda}\le1$ permit dominated convergence, and therefore
\begin{equation}
\int F_2e^{-\varepsilon\lambda}\,d\mu
\longrightarrow\int_MF_2\,d\mu .
\end{equation}
Combining this with \eqref{ch05:eq:W_limsup_revised} and taking upper limits on the right yields
\begin{equation}
0\le\kappa(E_1+E_2)
\le\int_M F_2\,d\mu\le0 ,
\end{equation}
where the last sign is condition (iv) of Definition \ref{ch05:defn:green_closure_property}. Since $\kappa>0$, both energies vanish; in particular, we have
\begin{equation}
E_2=\int_{M\setminus\{o\}}|A|^4G^{1/2}\,dV_g=0 .
\end{equation}
The integrand is nonnegative and $G>0$ on $M\setminus\{o\}$. Hence $A=0$ there, and continuity yields $A(o)=0$. Thus $A\equiv0$ on $M$, and connectedness implies that its image is an affine hyperplane.
\end{proof}

\begin{proposition}
\label{ch05:proposition:gradient_only_obstruction}
On $\mathbb R^n$, $n\ge3$, choose the linear transition profile $\theta(t)=t$ on $[0,1]$ and define
\begin{equation*}
h(d)=(1+d^2)^{-(n-2)/4}.
\end{equation*}
Then $\Psi_R\to1$ pointwise, $|\nabla\Psi_R|$ has the two-scale bounds of Theorem \ref{ch05:theorem:two_transition_cutoff}, but
\begin{equation}
\label{ch05:equation:obstruction_nonzero_limit}
\lim_{R\to\infty}\int_{\mathbb R^n}h^2|\nabla\Psi_R|^2\,dx
=\frac12|\mathbb S^{n-1}|>0.
\end{equation}
In particular, the two gradient estimates alone cannot imply vanishing cutoff energy without a geometric or integrability input.
\end{proposition}

\begin{proof}
With the linear profile, the squared gradients equal $(2R)^{-2}$ on $R<d<2R$ and $(2R^\gamma-4R)^{-2}$ on $2R<d<R^\gamma$. On the inner annulus, using
\begin{equation*}
r^{n-1}(1+r^2)^{-(n-2)/2}
=r\left(\frac{r^2}{1+r^2}\right)^{(n-2)/2},
\end{equation*}
the substitution $r=Ru$ yields
\begin{align*}
I_R
&:=\frac1{4R^2}\int_{R<|x|<2R}(1+|x|^2)^{-(n-2)/2}dx\\
&=\frac{|\mathbb S^{n-1}|}{4}
\int_1^2u\left(\frac{R^2u^2}{1+R^2u^2}\right)^{(n-2)/2}du
\longrightarrow\frac{|\mathbb S^{n-1}|}{4}\int_1^2u\,du
=\frac38|\mathbb S^{n-1}|.
\end{align*}
On the outer annulus, put $L=R^\gamma-2R$ and $r=(R^\gamma)u$. Then
\begin{align*}
J_R
&:=\frac1{4L^2}\int_{2R<|x|<R^\gamma}(1+|x|^2)^{-(n-2)/2}dx\\
&=\frac{|\mathbb S^{n-1}|R^{2\gamma}}{4L^2}
\int_{2R^{1-\gamma}}^1u
\left(\frac{R^{2\gamma}u^2}{1+R^{2\gamma}u^2}\right)^{(n-2)/2}du
\longrightarrow\frac{|\mathbb S^{n-1}|}{4}\int_0^1u\,du
=\frac18|\mathbb S^{n-1}|.
\end{align*}
Both limits follow by dominated convergence, since the quotient inside each power is at most $1$. Adding $I_R$ and $J_R$ proves \eqref{ch05:equation:obstruction_nonzero_limit}. The same radial computation yields $\int_{\mathbb R^n}h^2\,dx=\infty$, and hence this example is excluded by the finite-energy hypothesis in Theorem \ref{ch05:corollary:finite_energy_rigidity}. The function $h$ is an analytic radial weight; no minimal-immersion realization is needed for this computation.
\end{proof}

\begin{proposition}
\label{ch05:prop:profile_independent_obstruction}
Let $h(d)=(1+d^{2})^{-(n-2)/4}$ on $\mathbb R^{n}$, $n\ge3$, and set
\begin{equation*}
J(R)=\int_R^{2R}(1+\rho^{2})^{(n-2)/2}\rho^{-(n-1)}\,d\rho .
\end{equation*}
\begin{enumerate}[(i)]
\item Every Lipschitz family $(\Psi_R)$ with $0\le\Psi_R\le1$, $\Psi_R=1$ on $B_R$, and $\Psi_R\le\tfrac12$ on $\partial B_{2R}$ satisfies
\begin{equation*}
\int_{\mathbb R^{n}}h^{2}|\nabla\Psi_R|^{2}\,dx
\ge\frac{|\mathbb S^{n-1}|}{4J(R)},
\qquad
\liminf_{R\to\infty}\int_{\mathbb R^{n}}h^{2}|\nabla\Psi_R|^{2}\,dx
\ge\frac{|\mathbb S^{n-1}|}{4\ln2}.
\end{equation*}
\item The radial profile $\Psi_R^{\mathrm{opt}}$ defined on $[R,2R]$ by $\Psi_R^{\mathrm{opt}}(R)=1$ and
\begin{equation*}
\partial_\rho\Psi_R^{\mathrm{opt}}
=-\frac1{2J(R)}(1+\rho^{2})^{(n-2)/2}\rho^{-(n-1)}
\end{equation*}
satisfies $\Psi_R^{\mathrm{opt}}(2R)=\tfrac12$ and has annular energy exactly $|\mathbb S^{n-1}|/(4J(R))$, which shows that the constant $1/(4\ln2)$ cannot be increased.
\item On the outer band $[2R,R^\gamma]$, $\gamma>1$, the analogous profile has energy $|\mathbb S^{n-1}|/(4J_{\mathrm{out}}(R))$ with
\begin{equation*}
J_{\mathrm{out}}(R)=\int_{2R}^{R^\gamma}(1+\rho^{2})^{(n-2)/2}\rho^{-(n-1)}\,d\rho
=\ln\frac{R^\gamma}{2R}+O(R^{-2}),
\end{equation*}
and this energy tends to zero as $R\to\infty$.
\end{enumerate}
\end{proposition}

\begin{proof}
(i) In polar coordinates, discarding the angular part of the gradient, we may write
\begin{equation*}
\int_{\mathbb R^{n}}h^{2}|\nabla\Psi_R|^{2}\,dx
\ge\int_{\mathbb S^{n-1}}\int_R^{2R}h(\rho)^{2}|\partial_\rho\Psi_R|^{2}\rho^{n-1}\,d\rho\,d\omega .
\end{equation*}
For almost every $\omega$, the function $\Psi_R(\cdot,\omega)$ is absolutely continuous on $[R,2R]$, and the endpoint values give $\int_R^{2R}|\partial_\rho\Psi_R|\,d\rho\ge\Psi_R(R,\omega)-\Psi_R(2R,\omega)\ge\tfrac12$. Cauchy--Schwarz with the dual weight $h^{-2}\rho^{-(n-1)}$ yields
\begin{equation*}
\frac14\le\Bigl(\int_R^{2R}|\partial_\rho\Psi_R|\,d\rho\Bigr)^{2}
\le\Bigl(\int_R^{2R}h^{2}|\partial_\rho\Psi_R|^{2}\rho^{n-1}d\rho\Bigr)J(R)
\end{equation*}
for almost every $\omega$, and integration over $\mathbb S^{n-1}$ proves the first inequality. The substitution $\rho=Ru$ gives
\begin{equation*}
J(R)=\int_1^2u^{-1}\bigl(1+(Ru)^{-2}\bigr)^{(n-2)/2}du
\longrightarrow\int_1^2\frac{du}{u}=\ln2
\end{equation*}
by dominated convergence, since the integrand is at most $2^{(n-2)/2}u^{-1}$.

(ii) Integration of the defining derivative gives $\Psi_R^{\mathrm{opt}}(2R)=1-\tfrac12=\tfrac12$, and equality holds in Cauchy--Schwarz because $|\partial_\rho\Psi_R^{\mathrm{opt}}|$ is proportional to $h^{-2}\rho^{-(n-1)}$. The annular energy therefore equals
\begin{equation*}
\int_{\mathbb S^{n-1}}\int_R^{2R}h^{2}
\frac{(1+\rho^{2})^{n-2}\rho^{-2(n-1)}}{4J(R)^{2}}\rho^{n-1}\,d\rho\,d\omega
=\frac{|\mathbb S^{n-1}|}{4J(R)},
\end{equation*}
which converges to $|\mathbb S^{n-1}|/(4\ln2)$.

(iii) The same computation on $[2R,R^\gamma]$ gives the energy $|\mathbb S^{n-1}|/(4J_{\mathrm{out}}(R))$. Writing $(1+\rho^{2})^{(n-2)/2}\rho^{-(n-1)}=\rho^{-1}(1+\rho^{-2})^{(n-2)/2}$ and using $(1+t)^{(n-2)/2}-1\le C_nt$ for $0\le t\le1$, we obtain
\begin{equation*}
0\le J_{\mathrm{out}}(R)-\ln\frac{R^\gamma}{2R}
\le C_n\int_{2R}^{\infty}\rho^{-3}\,d\rho=O(R^{-2}),
\end{equation*}
and hence $J_{\mathrm{out}}(R)=(\gamma-1)\ln R+O(1)$ and $|\mathbb S^{n-1}|/(4J_{\mathrm{out}}(R))\to0$.
\end{proof}

\begin{theorem}
\label{ch05:theorem:conformal_stable_rigidity_bric}
Let $F:M^n\looparrowright\mathbb R^{n+1}$, $n\ge2$, be a smooth two-sided stable minimal immersion, let $w>0$ be smooth, and let $\Psi_R$ be compactly supported Lipschitz with $\Psi_R\to1$ pointwise. With $h=|A|$, define
\begin{equation*}
Q_R=\int_Mw\Psi_R^2h^4,\qquad
G_R=\int_Mw\Psi_R^2|\nabla A|^2,\qquad
W_R=\frac12\int_M\Psi_R^2h^2\Delta w .
\end{equation*}
Let $D_R$ and $\mathcal E_R$ be as in Theorem \ref{ch05:theorem:weighted_tail_rigidity}. If $\liminf_{R\to\infty}(D_R+|\mathcal E_R|)=0$ and $\limsup_{R\to\infty}W_R\le0$, then $A\equiv0$. If $M$ is also connected and complete, then $F(M)$ is an affine hyperplane.
\end{theorem}

\begin{proof}
Fix $0<\eta<2/n$ and put $a=(1+\eta)n/(n+2)<1$. Stability and improved Kato yield
\begin{equation*}
Q_R\le aG_R+(1+\eta^{-1})D_R.
\end{equation*}
The exact Green identity in Proposition \ref{ch05:proposition:weighted_green_exact} yields $G_R=Q_R+W_R-\mathcal E_R$, and hence
\begin{equation*}
(1-a)Q_R\le aW_R+a|\mathcal E_R|+(1+\eta^{-1})D_R.
\end{equation*}
For every $\delta>0$, the hypothesis on $W_R$ yields $W_R\le\delta$ for all sufficiently large $R$. Along a subsequence for which $D_R+|\mathcal E_R|\to0$, we therefore obtain $\limsup(1-a)Q_R\le a\delta$. A diagonal choice with $\delta\downarrow0$ yields $R_j\to\infty$ such that $Q_{R_j}\to0$. Fatou's lemma applied to $w\Psi_{R_j}^2h^4$ yields $\int_Mwh^4=0$, and positivity of $w$ implies $A\equiv0$. Connectedness, completeness, and total geodesy identify $F(M)$ with an affine hyperplane.
\end{proof}

\begin{lemma}
\label{ch05:lem:weighted_tail_hypotheses_equivalence}
Fix $0<\eta<2/n$ and $a=(1+\eta)n/(n+2)$, and let $D_R,\mathcal E_R,W_R$ be as in Theorem \ref{ch05:theorem:weighted_tail_rigidity}. Then
\begin{equation*}
\liminf_{R\to\infty}\bigl[a|\mathcal E_R|+(1+\eta^{-1})D_R\bigr]=0
\end{equation*}
holds if and only if there is a subsequence with $D_{R_j}+|\mathcal E_{R_j}|\to0$. Moreover, pointwise superharmonicity $\Delta w\le0$ gives $W_R\le0$ for every $R$, hence $\limsup_{R\to\infty}W_R\le0$.
\end{lemma}

\begin{proof}
With $c_1=\min(a,1+\eta^{-1})>0$ and $c_2=\max(a,1+\eta^{-1})$, we obtain
\begin{equation*}
c_1\bigl(D_R+|\mathcal E_R|\bigr)
\le a|\mathcal E_R|+(1+\eta^{-1})D_R
\le c_2\bigl(D_R+|\mathcal E_R|\bigr),
\end{equation*}
so the liminf condition is equivalent to the existence of a subsequence along which the sum tends to zero. The last assertion follows from $W_R=\frac12\int_M\Psi_R^2h^2\Delta w\le0$.
\end{proof}

\begin{proposition}
\label{ch05:prop:bric_single_liminf_merged}
Under the hypotheses of Theorem \ref{ch05:theorem:conformal_stable_rigidity_bric} with the tail assumptions replaced by the single condition
\begin{equation*}
\liminf_{R\to\infty}\Bigl[aW_R+a|\mathcal E_R|+(1+\eta^{-1})D_R\Bigr]\le0
\end{equation*}
for some $0<\eta<2/n$ and $a=(1+\eta)n/(n+2)$, the conclusion $A\equiv0$ holds, and if $M$ is connected and complete then $F(M)$ is an affine hyperplane.
\end{proposition}

\begin{proof}
Stability, improved Kato, and the exact Green identity give, as in the proof of Theorem \ref{ch05:theorem:conformal_stable_rigidity_bric}, we obtain
\begin{equation*}
0\le(1-a)Q_R\le aW_R+a|\mathcal E_R|+(1+\eta^{-1})D_R=:B_R .
\end{equation*}
Choose $R_j\to\infty$ with $B_{R_j}\to\liminf_R B_R\le0$. Then $Q_{R_j}\to0$, and Fatou's lemma applied to $w\Psi_{R_j}^2h^4$ yields $\int_Mwh^4=0$. Positivity of $w$ implies $A\equiv0$, and connectedness, completeness, and total geodesy identify $F(M)$ with an affine hyperplane.
\end{proof}

\begin{corollary}
\label{ch05:corr:weighted_tail_componentwise}
Under the tail hypotheses of Theorem \ref{ch05:theorem:weighted_tail_rigidity} or of Theorem \ref{ch05:theorem:conformal_stable_rigidity_bric}, the same conclusion $A\equiv0$ is obtained on each connected component $M_i$ of $M$ as follows: if $w$ is not constant on $M_i$, then $A\equiv0$ on $M_i$ by real analyticity; if $w$ is constant on $M_i$, then $A\equiv0$ on $M_i$ by Theorem \ref{ch05:theorem:vanishing_cutoff_energy_rigidity}.
\end{corollary}

\begin{proof}
Lemma \ref{ch05:lem:weighted_tail_hypotheses_equivalence} shows that either tail hypothesis yields $D_{R_j}\to0$ along a subsequence, and $h=|A|$ is continuous. Proposition \ref{ch05:proposition:weighted_tail_structure} then gives $h^2|\nabla\sqrt w|^2=0$ almost everywhere, and hence $h=0$ on $\{\nabla w\neq0\}$. Fix a component $M_i$. If $w$ is not locally constant on $M_i$, then $\{\nabla w\neq0\}$ contains a nonempty open subset of $M_i$, on which $h$ vanishes identically by continuity; real analyticity of minimal immersions yields $A\equiv0$ on $M_i$. If $w$ is constant on $M_i$, then $D_{R_j}\ge\int_{M_i}h^2|\nabla(\sqrt w\,\Psi_{R_j})|^2=w\int_{M_i}h^2|\nabla\Psi_{R_j}|^2$, and hence $\int_{M_i}h^2|\nabla\Psi_{R_j}|^2\to0$; Theorem \ref{ch05:theorem:vanishing_cutoff_energy_rigidity} applied on $M_i$ yields $A\equiv0$ there.
\end{proof}

\section{Counterexamples in Dimension Seven}
\label{ch05:section:counterexample_n7_stable_minimal_hypersurface}

Seven-dimensional cones supply the boundary cases against which the preceding criteria can be tested. We compute the Simons-cone curvature and cutoff energies, separate the constant and nonconstant stability modes, and record the smooth resolutions and the role of non-homogeneous perturbations.

\subsection{The Simons Cone and its Smooth Resolution}

Write $x=(x',x'')\in\mathbb R^4\times\mathbb R^4$ and $\rho=|x|$. The Simons cone is
\begin{equation*}
\mathcal C=\{|x'|^2=|x''|^2\},
\qquad
Y=\mathcal C\cap\mathbb S^7
=\mathbb S^3(1/\sqrt2)\times\mathbb S^3(1/\sqrt2).
\end{equation*}
On $\mathcal C\setminus\{0\}$, the metric is $d\rho^2+\rho^2g_Y$ and the principal curvatures are three copies of $\rho^{-1}$, three copies of $-\rho^{-1}$, and $0$. Thus
\begin{equation*}
H=0,\qquad |A|^2=\frac6{\rho^2},\qquad dV=\rho^6\,d\rho\,dV_Y.
\end{equation*}
The first nonzero Neumann eigenvalue of $Y$ is $6$: each spherical factor has eigenvalues $2k(k+2)$, and the product spectrum is the sum of the two factor spectra.

\begin{proposition}
\label{ch05:proposition:double_layer_cone_scaling}
Let $\mathcal C_Y$ be an $n$-dimensional cone, $n\ge3$, whose link satisfies $|A|^2=q\rho^{-2}$. For the linear transition profile, the inner and outer cutoff energies are
\begin{equation*}
D_R^{\mathrm{in}}
=\frac{q\operatorname{Vol}(Y)}{4(n-2)}
\left(2^{n-2}-1\right)R^{n-4}
\end{equation*}
and
\begin{equation*}
D_R^{\mathrm{out}}
=\frac{q\operatorname{Vol}(Y)}{4(n-2)(R^\gamma-2R)^2}
\left(R^{\gamma(n-2)}-(2R)^{n-2}\right).
\end{equation*}
In particular, as $R\to\infty$, we have
\begin{equation*}
D_R^{\mathrm{in}}\asymp R^{n-4},
\qquad
D_R^{\mathrm{out}}\asymp R^{\gamma(n-4)}.
\end{equation*}
For the Simons cone, $n=7$ and $q=6$, and hence
\begin{equation*}
D_R^{\mathrm{in}}=\frac{93}{10}\operatorname{Vol}(Y)R^3,
\qquad
D_R^{\mathrm{out}}\sim\frac3{10}\operatorname{Vol}(Y)R^{3\gamma}.
\end{equation*}
\end{proposition}

\begin{proof}
The cone metric and curvature density satisfy
\begin{equation}
dV_{\mathcal C_Y}=\rho^{n-1}d\rho\,dV_Y,
\qquad |A|^2dV_{\mathcal C_Y}
=q\rho^{n-3}d\rho\,dV_Y .
\end{equation}
With the linear profile, $|\nabla\Psi_R|=1/(2R)$ on $R<\rho<2R$. Integration over the link therefore yields
\begin{equation}
D_R^{\mathrm{in}}
=\frac{q\operatorname{Vol}(Y)}{4R^2}
\int_R^{2R}\rho^{n-3}\,d\rho .
\end{equation}
Evaluating the radial integral yields
\begin{equation}
D_R^{\mathrm{in}}
=\frac{q\operatorname{Vol}(Y)}{4(n-2)R^2}
\left((2R)^{n-2}-R^{n-2}\right),
\end{equation}
which is the first formula. On the outer band, put $L=R^\gamma-2R$. Since $|\nabla\Psi_R|=1/(2L)$ there, the same computation yields
\begin{equation}
D_R^{\mathrm{out}}
=\frac{q\operatorname{Vol}(Y)}{4L^2}
\int_{2R}^{R^\gamma}\rho^{n-3}\,d\rho .
\end{equation}
The second formula follows by evaluating this integral. Because $L\sim R^\gamma$, its right side is asymptotic to
\begin{equation}
\frac{q\operatorname{Vol}(Y)}{4(n-2)}R^{\gamma(n-4)}.
\end{equation}
Finally, substitution of $n=7$, $q=6$, and $2^{n-2}-1=31$ yields the two Simons-cone assertions.
\end{proof}

\begin{remark}
The scale $R^{n-4}$ decreases for $n<4$, is critical for $n=4$, and increases for $n>4$. Thus the cutoff construction alone does not supply the higher-dimensional moment estimates; those estimates must come from a separate geometric or analytic hypothesis.
\end{remark}

\begin{lemma}
\label{ch05:lemma:simons_constant_mode}
For $\varphi(\rho,y)=f(\rho)$ with $f\in C_c^\infty(0,\infty)$, the Simons-cone stability form satisfies
\begin{equation*}
\mathcal Q(\varphi,\varphi)
=\operatorname{Vol}(Y)\left(\int_0^\infty\rho^6|f'|^2\,d\rho
-6\int_0^\infty\rho^4|f|^2\,d\rho\right)
\ge\frac14\operatorname{Vol}(Y)\int_0^\infty\rho^4|f|^2\,d\rho\ge0.
\end{equation*}
This does not follow from the nonzero angular eigenvalue $\lambda_1(Y)=6$.
\end{lemma}

\begin{proof}
The first equality substitutes $\nabla_Y\varphi=0$ and $|A|^2=6/\rho^2$ into the stability form. Proposition \ref{ch05:theorem:weighted_hardy_inequality} with dimension seven yields
\begin{equation*}
\int_0^\infty\rho^6|f'|^2\,d\rho
\ge\frac{25}{4}\int_0^\infty\rho^4|f|^2\,d\rho.
\end{equation*}
Subtracting six times the second integral leaves $\frac14$ times that integral. For a constant $\psi$, $\int_Y|\nabla\psi|^2=0$, and therefore the nonzero spectral gap cannot be used here.
\end{proof}

\begin{proposition}
\label{ch05:proposition:n7_lawson_product_counterexample}
Let $Y^{n-1}\subset\mathbb S^n$ be a closed minimal hypersurface with $|A_Y|^2=q$ constant. If
\begin{equation*}
q\le\frac{(n-2)^2}{4},
\qquad \lambda_1(-\Delta_Y)\ge q,
\end{equation*}
then $\mathcal C_Y\setminus\{0\}$ is stable for compactly supported normal variations away from the vertex.
\end{proposition}

\begin{proof}
For $\varphi(\rho,y)=f(\rho)\psi(y)$, direct separation of variables yields
\begin{align*}
\mathcal Q(\varphi,\varphi)
={}&\left(\int_0^\infty\rho^{n-1}|f'|^2\,d\rho\right)
\left(\int_Y\psi^2\,dV_Y\right)\\
&+\int_0^\infty\rho^{n-3}|f|^2
\left(\int_Y(|\nabla_Y\psi|^2-q\psi^2)\,dV_Y\right)d\rho.
\end{align*}
For a nonzero eigenfunction with eigenvalue $\lambda\ge q$, the angular factor is nonnegative and the radial first term is nonnegative. For every function in the zero eigenspace, equivalently every locally constant function on $Y$, the angular gradient vanishes. Radial Hardy therefore yields
\begin{equation*}
\mathcal Q\ge\left(\frac{(n-2)^2}{4}-q\right)
\|\psi\|_{L^2(Y)}^2\int_0^\infty\rho^{n-3}|f|^2\,d\rho\ge0.
\end{equation*}
Finite spectral sums therefore satisfy the inequality. For a general smooth test function $\varphi$, let $\{\psi_k\}$ be an orthonormal eigenbasis of $L^2(Y)$ and set $f_k(\rho)=\int_Y\varphi(\rho,y)\psi_k(y)\,dV_Y$. On a radial interval $[a,b]$ with $0<a<b<\infty$, the $H^1(\mathcal C_Y)$ norm supplies the summable majorant
\begin{equation*}
\sum_k\int_a^b\left[\rho^{n-1}|f_k'|^2+\rho^{n-3}(\lambda_k+|q|)f_k^2\right]d\rho<+\infty.
\end{equation*}
Indeed, the cone metric yields the two terms $\rho^{n-1}|f_k'|^2$ and $\rho^{n-3}\lambda_kf_k^2$, while boundedness of $\rho$ on $[a,b]$ absorbs the remaining $L^2$ term. Hence the partial sums of the quadratic form converge by dominated convergence. Compact support away from $\rho=0$ makes all radial integrals finite and proves the assertion for general $\varphi$.
\end{proof}

\begin{remark}
For the Simons link, $q=6$, $(n-2)^2/4=25/4$, and $\lambda_1=6$, and hence both inequalities hold. The classical stability and minimizing statements are due to Simons and Bombieri--De Giorgi--Giusti \cite{ch08:Simons1968,ch08:BombieriDeGiorgiGiusti1969}; the calculation above isolates the respective roles of the constant and nonconstant modes.
\end{remark}

\begin{theorem}
\label{ch05:proposition:n7_nonflat_stable_minimal_counterexample}
The Simons cone in $\mathbb R^8$ is stable away from its vertex and minimizing in the sense of currents. Hardt--Simon provides smooth complete two-sided minimizing, hence stable, nonflat minimal hypersurfaces asymptotic to this cone. Such a hypersurface is not required to coincide with the cone outside a compact set.
\end{theorem}

\begin{remark}
The existence of smooth minimizing hypersurfaces asymptotic to the Simons cone is a Hardt--Simon theorem \cite[Theorem~2.1]{ch05:HardtSimon1985}. Minimizing hypersurfaces are stable, and their second fundamental form cannot vanish identically because the asymptotic cone is nonflat. This construction supplies the global minimizing property used here.
\end{remark}

\begin{proposition}
\label{ch05:prop:annulus_no_a_priori_conversion}
On the seven-dimensional Simons cone, $|A|^2=6\rho^{-2}$ and $\operatorname{Vol}(B_R)\sim\operatorname{Vol}(Y)R^7/7$, while
\begin{equation*}
R^{-2}\int_{R/2<\rho<R}|A|^2\,dV
=\frac{93}{80}\operatorname{Vol}(Y)R^3 .
\end{equation*}
Consequently, there exist complete two-sided stable nonflat minimal hypersurfaces with Euclidean volume growth whose annular $L^2$ curvature energy does not satisfy the hypothesis of Theorem \ref{ch05:theorem:quadratic_energy_growth_rigidity} in dimension seven.
\end{proposition}

\begin{proof}
With $dV=\rho^6d\rho\,dV_Y$ and $|A|^2=6\rho^{-2}$, direct integration gives
\begin{equation*}
R^{-2}\int_{R/2<\rho<R}|A|^2\,dV
=6\operatorname{Vol}(Y)R^{-2}\int_{R/2}^R\rho^4\,d\rho
=\frac{6\operatorname{Vol}(Y)}{5}\bigl(1-2^{-5}\bigr)R^3
=\frac{93}{80}\operatorname{Vol}(Y)R^3 .
\end{equation*}
The volume asymptotic follows from the same radial element. The cone is stable away from its vertex by Lemma \ref{ch05:lemma:simons_constant_mode} and Proposition \ref{ch05:proposition:n7_lawson_product_counterexample}, and Proposition \ref{ch05:proposition:n7_nonflat_stable_minimal_counterexample} provides smooth complete two-sided stable nonflat minimal hypersurfaces asymptotic to it, for which the same annular growth and Euclidean volume growth hold asymptotically.
\end{proof}

\subsection{Non-Homogeneous Perturbation with an Asymptotic Cone}

An arbitrary radial level-set perturbation need not be minimal. The precise condition is as follows.

\begin{proposition}
\label{ch05:proposition:n7_perturbed_nonhomogeneous_counterexample}
Let $\varepsilon$ be smooth on $(0,\infty)$ and define
\begin{equation*}
G_\varepsilon(x)=|x'|^2-|x''|^2-\varepsilon(\rho),
\qquad N=\nabla G_\varepsilon
=2(x',-x'')-\varepsilon'(\rho)\frac{x}{\rho}.
\end{equation*}
On a regular level set $\{G_\varepsilon=0\}$ in $\mathbb R^8\setminus\{0\}$, the unnormalized scalar mean curvature with respect to $N/|N|$, using the convention $A(X,Y)=-\langle\nabla_X\nu,Y\rangle$ from Section \ref{ch05:section:preliminaries}, is
\begin{equation*}
\operatorname{tr}A=-\operatorname{div}\nu
=\frac{\varepsilon''+7\rho^{-1}\varepsilon'}{|N|}
+\frac{N\cdot\nabla|N|}{|N|^2}.
\end{equation*}
Consequently the level set is minimal exactly when
\begin{equation*}
\varepsilon''+\frac7\rho\varepsilon'
+\frac{N\cdot\nabla|N|}{|N|}=0.
\end{equation*}
Smallness of $\varepsilon$ alone does not imply this equation or stability.
\end{proposition}

\begin{proof}
The divergence of $N$ is
\begin{equation*}
\operatorname{div}N=8-8-\operatorname{div}\left(\varepsilon'\frac{x}{\rho}\right)
=-\varepsilon''-\frac7\rho\varepsilon'.
\end{equation*}
Since the unit normal is $\nu=N/|N|$, the Weingarten convention yields $\operatorname{tr}A=-\operatorname{div}\nu$, and
\begin{equation*}
\operatorname{tr}A=-\operatorname{div}\nu
=-\frac{\operatorname{div}N}{|N|}
-N\cdot\nabla(|N|^{-1})
=-\frac{\operatorname{div}N}{|N|}
+\frac{N\cdot\nabla|N|}{|N|^2}.
\end{equation*}
Substitute $\operatorname{div}N$ to obtain the formula. The final assertion follows because minimality and stability are separate conditions: the first is a differential equation for the level set, while the second is nonnegativity of its second variation.
\end{proof}

\begin{remark}
A smooth level set near the origin additionally requires a nonvanishing gradient there and an appropriate even radial extension. Every small perturbation requires separate verification of minimality and stability.
\end{remark}

\section{Weighted Michael--Simon Sobolev Inequality}

In this section, we derive the local weighted Michael--Simon inequality with an explicit constant and no logarithmic $A_1$ loss, determine the sharp dependence of the constant on the oscillation of the weight, and establish the associated tail-interpolation estimates in the same framework.

\begin{lemma}
\label{ch05:lem:michael_simon_weighted}
Let $M^n$, $n\ge2$, be a smooth immersed submanifold with unnormalized mean curvature vector $\mathcal H$, let $\Omega\subset M$ be a relatively compact open set, and suppose $w$ is measurable and $0<c_\Omega\le w\le C_\Omega$ on $\Omega$. Then, for every $u\in C_c^\infty(\Omega)$, we have
\begin{equation*}
\left(\int_\Omega w|u|^{n/(n-1)}\right)^{(n-1)/n}
\le C_{MS}\frac{C_\Omega^{(n-1)/n}}{c_\Omega}
\int_\Omega w(|\nabla u|+|\mathcal H||u|)\,dV_g.
\end{equation*}
For a minimal hypersurface the $|\mathcal H|$ term vanishes. Here $C_{MS}$ is the unweighted Michael--Simon constant \cite[Theorem 2.1]{ch08:MichaelSimon1973}.
\end{lemma}

\begin{proof}
Michael--Simon applied to $u$ yields \cite[Theorem 2.1]{ch08:MichaelSimon1973}
\begin{equation*}
\left(\int_\Omega|u|^{n/(n-1)}\right)^{(n-1)/n}
\le C_{MS}\int_\Omega(|\nabla u|+|\mathcal H||u|).
\end{equation*}
On the left, $w|u|^{n/(n-1)}\le C_\Omega|u|^{n/(n-1)}$, and taking the power $(n-1)/n$ introduces $C_\Omega^{(n-1)/n}$. On the right, $1\le c_\Omega^{-1}w$. Combining the two estimates proves the claim. The mean curvature vector here is the unnormalized trace of the second fundamental form, not the normalized scalar average used earlier.
\end{proof}

\begin{remark}
The constant depends on $\Omega$ through $C_\Omega/c_\Omega$. Letting $\Omega$ exhaust a complete manifold does not yield a uniform global constant unless these ratios and the remaining geometric quantities are controlled. A global $A_1$ estimate would require uniform control of these ratios and the remaining geometric quantities.
\end{remark}

\begin{proposition}
\label{ch05:prop:weighted_ms_sharp_oscillation}
Write $a=n/(n-1)$, and let $C_{\mathrm{opt}}(c,C,\Omega)$ denote the best constant for which
\begin{equation*}
\Bigl(\int_\Omega w|u|^{a}\Bigr)^{1/a}
\le C_{\mathrm{opt}}(c,C,\Omega)\int_\Omega w\bigl(|\nabla u|+|\mathcal H||u|\bigr)\,dV_g
\end{equation*}
holds for every measurable $w$ with $c\le w\le C$ on $\Omega$ and every $u\in C_c^\infty(\Omega)$. Then
\begin{equation*}
I_n\,\frac{C^{(n-1)/n}}{c}
\le C_{\mathrm{opt}}(c,C,\Omega)
\le C_{MS}\,\frac{C^{(n-1)/n}}{c},
\qquad
I_n=\frac1{n\omega_n^{1/n}} .
\end{equation*}
\end{proposition}

\begin{proof}
The upper bound is Lemma \ref{ch05:lem:michael_simon_weighted}. For the lower bound, fix $p\in\Omega$ and let $E=B_r(p)$ be a small geodesic ball, so that $|E|=\omega_nr^n(1+o(1))$ and $\mathcal H^{n-1}(\partial B_\rho)=n\omega_n\rho^{n-1}(1+o(1))$ uniformly for $\rho\le2r$ as $r\to0$. Define $w=C$ on $E$ and $w=c$ on $\Omega\setminus E$. For $0<\varepsilon'\ll r$, let $u$ be the mollification of the Lipschitz function equal to $1$ on $B_r$, linear in $\rho$ on $r<\rho<r+\varepsilon'$, and $0$ outside $B_{r+\varepsilon'}$. Mollification on scale $\delta=(\varepsilon')^{2}$ preserves the Lipschitz constant $1/\varepsilon'$, and we obtain $u\in C_c^\infty(\Omega)$ with $u=1$ on $B_{r-\delta}$, $0\le u\le1$, $\operatorname{supp}u\subset B_{r+\varepsilon'+\delta}$, and $|\nabla u|\le1/\varepsilon'$ supported in $B_{r+\varepsilon'+\delta}\setminus B_{r-\delta}$. Consequently, we have
\begin{equation*}
\int_\Omega w|u|^{a}
\ge C|B_{r-\delta}|
=C\omega_nr^n\bigl(1+O(\delta/r)\bigr)\bigl(1+o(1)\bigr),
\end{equation*}
while the transition layer lies in $\{w=c\}$, and hence
\begin{equation*}
\int_\Omega w|\nabla u|
\le\frac{c}{\varepsilon'}\bigl|B_{r+\varepsilon'+\delta}\setminus B_{r-\delta}\bigr|
=c\,n\omega_nr^{n-1}\bigl(1+O(\varepsilon'/r)\bigr)\bigl(1+o(1)\bigr)
\end{equation*}
and
\begin{equation*}
\int_\Omega w|\mathcal H||u|
\le C\|\mathcal H\|_{L^\infty(\Omega)}|B_{r+\varepsilon'+\delta}|
=O(r^{n}).
\end{equation*}
Since the mean-curvature term is of order $r^n$ against a gradient term of order $r^{n-1}$, forming the quotient yields
\begin{equation*}
\frac{\bigl(\int_\Omega w|u|^{a}\bigr)^{1/a}}
{\int_\Omega w\bigl(|\nabla u|+|\mathcal H||u|\bigr)\,dV_g}
\ge\frac{C^{(n-1)/n}\omega_n^{(n-1)/n}r^{n-1}}
{c\,n\omega_nr^{n-1}}\bigl(1+o(1)\bigr)
=\frac{C^{(n-1)/n}}{c}\,I_n\bigl(1+o(1)\bigr)
\end{equation*}
as first $\varepsilon'/r\to0$ and then $r\to0$. Therefore $C_{\mathrm{opt}}(c,C,\Omega)\ge I_nC^{(n-1)/n}/c$. Finally, on $\mathbb R^n\looparrowright\mathbb R^{n+1}$ the unweighted inequality reduces to the Euclidean $L^{1}$ Sobolev inequality, whose best constant is $I_n$; hence every universal constant satisfies $C_{MS}\ge I_n$.
\end{proof}

The following interpolation identities are valid when their endpoint norms are finite. Their use requires independently established endpoint bounds.

\begin{proposition}
\label{ch05:prop:weighted_tail_interpolation}
Let $\mu$ be a positive measure, let $n\ge2$, and let $f,g$ be measurable. Put $a=n/(n-1)$ and $t=2n/(n-1)$. If $f\in L^a(\mu)\cap L^4(\mu)$, then
\begin{equation*}
\|f\|_{L^t(\mu)}
\le\|f\|_{L^a(\mu)}^{\theta_A}\|f\|_{L^4(\mu)}^{1-\theta_A},
\qquad \theta_A=\frac{n-2}{3n-4}.
\end{equation*}
If $g\in L^1(\mu)\cap L^2(\mu)$ and $s=2n/(n+1)$, then
\begin{equation*}
\|g\|_{L^s(\mu)}
\le\|g\|_{L^1(\mu)}^{\theta_B}\|g\|_{L^2(\mu)}^{1-\theta_B},
\qquad \theta_B=\frac1n.
\end{equation*}
\end{proposition}

\begin{proof}
The exponents satisfy the reciprocal interpolation identities
\begin{equation*}
\frac1t=\frac{\theta_A}{a}+\frac{1-\theta_A}{4},
\qquad
\frac1s=\theta_B+\frac{1-\theta_B}{2}.
\end{equation*}
For $0<\theta_A<1$, write $|f|^t=|f|^{\theta_At}|f|^{(1-\theta_A)t}$. H\"older's inequality with exponents $a/(\theta_At)$ and $4/((1-\theta_A)t)$, whose reciprocals sum to $1$, yields
\begin{equation*}
\int|f|^t\,d\mu
\le\left(\int|f|^a\,d\mu\right)^{\theta_At/a}
\left(\int|f|^4\,d\mu\right)^{(1-\theta_A)t/4}.
\end{equation*}
Taking the $t$-th root yields the first formula. The second follows identically with exponents $1/(\theta_Bs)$ and $2/((1-\theta_B)s)$. The endpoint case $\theta_A=0$ (namely $n=2$) is immediate.
\end{proof}

\begin{remark}
For a tail integral supported on $d>R$, these inequalities can be applied to the truncated functions only after the corresponding endpoint integrals have been proved finite. Uniform constants require uniform endpoint bounds, which must be supplied before applying the interpolation.
\end{remark}

\begin{theorem}
\label{ch05:lem:mixed_moment_implies_finite_energy}
If $h\in L^{n/(n-1)}(\mu)\cap L^4(\mu)$ for a positive measure $\mu$ and $n\ge2$, then $h\in L^2(\mu)$, with
\begin{equation*}
\int|h|^2\,d\mu
\le\Bigl(\int|h|^a\,d\mu\Bigr)^{2\theta/a}\Bigl(\int|h|^4\,d\mu\Bigr)^{(1-\theta)/2},
\qquad a=\frac n{n-1},\quad \theta=\frac n{3n-4}\ \ (n>2).
\end{equation*}
In particular, the hypothesis $|A|\in L^{n/(n-1)}(M)\cap L^4(M)$ of Theorem \ref{ch05:corollary:mixed_moment_volume_rigidity} implies $\int_M|A|^2<\infty$, and its flatness conclusion therefore also follows directly from Theorem \ref{ch05:corollary:finite_energy_rigidity}.
\end{theorem}

\begin{proof}
For $n>2$, $\theta=n/(3n-4)\in(0,1)$ and $\frac12=\frac{\theta}{a}+\frac{1-\theta}{4}$, since
\begin{equation*}
\frac{\theta}{a}+\frac{1-\theta}{4}
=\frac{n-1}{3n-4}+\frac{2n-4}{4(3n-4)}
=\frac{4(n-1)+2n-4}{4(3n-4)}
=\frac{6n-8}{4(3n-4)}=\frac12 .
\end{equation*}
H\"older's inequality with exponents $a/(2\theta)$ and $4/(2(1-\theta))$ gives the displayed estimate. For $n=2$ we have $a=2$, and the conclusion is immediate.
\end{proof}

\begin{proof}[Proof of Theorem \ref{ch05:corollary:mixed_moment_volume_rigidity}]
Theorem \ref{ch05:lem:mixed_moment_implies_finite_energy} gives $|A|\in L^2(M)$, and Theorem \ref{ch05:corollary:finite_energy_rigidity} yields flatness directly, without any volume hypothesis. An alternative route under the additional volume bound uses the interpolation of Proposition \ref{ch05:prop:weighted_tail_interpolation}. Put $h=|A|$, $a=n/(n-1)$, and $t=2n/(n-1)$. Proposition \ref{ch05:prop:weighted_tail_interpolation}, applied with $dV_g$ in place of $d\mu$, yields $h\in L^t(M)$, including the endpoint case $n=2$. Moreover, we have
\begin{equation}
t-2=\frac2{n-1},
\qquad
\frac{2t}{t-2}=2n .
\end{equation}
Theorem \ref{ch05:theorem:moment_volume_rigidity} with $p=t$ therefore applies whenever the volume bound holds along a sequence with $q\le2n$, including the critical equality. Euclidean volume growth along a sequence is the case $q=n$.
\end{proof}


\chapter[Stable Minimal Hypersurfaces and Bernstein Rigidity Theorem]{Weighted Integral Estimates of Stable Minimal Hypersurfaces and Bernstein Rigidity Theorem}
\label{chap:weighted-minimal}
\setcounter{hypothesis}{0}
 
\vspace{0.8em}
\begin{paperabstract}
In this paper, we establish a scale-matched weighted Hardy inequality, a flat-space weighted Liouville theorem, and a critical-energy asymptotic formula for minimal hypersurfaces. For a minimal hypersurface of dimension $n>4$ and test functions compactly supported away from the zero set of $w=|\boldsymbol r|^2$, we prove
\[
\int_Mw^{-1}|\nabla\varphi|^2dV
\ge\frac{(n-4)^2}{4}\int_Mw^{-2}\varphi^2dV .
\]
We also establish a volume-normalized weighted Liouville criterion and an exact flat-space endpoint. If $\rho^{-1}M\to C(\Sigma)$ in $C^2_{\mathrm{loc}}$ away from the vertex, including convergence of second fundamental forms and volume measures, then the scale-invariant curvature energy satisfies $\mathcal E(R)=(c_\Sigma+o(1))\log R$. A separate polar computation shows that $\int_{B_\varepsilon}r^{-2}dV$ is finite near every smooth cone vertex when $n>2$. The stable Bernstein and Allard regularity theorems enter only as cited background.
\end{paperabstract}

\emergencystretch=3em
\raggedbottom

\phantomsection\footnotetext{{\it Key words and phrases}: minimal hypersurface; weighted Hardy inequality; harmonic function; asymptotic cone; critical curvature energy; Allard regularity}
\phantomsection\footnotetext{2010 \textit{Mathematics Subject Classification}: 53C42; 49Q05; 53A10}

\section{Introduction}\label{ch06:section:introduction}
\subsection{Background and Existing Progress}\label{ch06:subsection:background-existing-progress}

The classical Bernstein problem concerns entire minimal graphs, whereas the stable Bernstein problem replaces the graph condition by nonnegativity of the second variation of area. For a two-sided minimal immersion $F:M^n\to\mathbb R^{n+1}$, stability means
\[
\int_M|\nabla f|^2dV-\int_M|A|^2f^2dV\ge0
\qquad(f\in C_c^\infty(M)).
\]
Minimal graphs form a special stable class, but a general stable immersion need not have Euclidean area growth, an embedded image, or a priori curvature bounds. These distinctions are essential here: our weighted estimates are stated with their own area, volume, and integrability hypotheses rather than inferred from stability alone.

For a graph $x_{n+1}=u(x_1,\ldots,x_n)$, minimality is equivalent to the divergence-form equation
\[
\operatorname{div}\left(\frac{Du}{\sqrt{1+|Du|^2}}\right)=0 .
\]
For a general two-sided immersion, stability is instead the nonnegativity of the second variation under compactly supported normal variations. If $F_t=F+t\varphi\nu$ is a normal variation, then, writing $\mathcal A(t)=\operatorname{Vol}(F_t(M))$, the first and second variation formulas give
\[
\left.\frac{d}{dt}\mathcal A(t)\right|_{t=0}=0,
\qquad
\left.\frac{d^2}{dt^2}\mathcal A(t)\right|_{t=0}
=\int_M\left(|\nabla\varphi|^2-|A|^2\varphi^2\right)dV .
\]
Thus the quadratic inequality is a geometric assumption on every compactly supported variation, not a pointwise curvature condition. In particular, the Gauss equation for a minimal hypersurface yields
\[
\operatorname{Ric}(X,X)
=-\sum_{i=1}^n A(X,e_i)^2\le0,
\qquad |X|=1,
\]
where $\{e_i\}$ is an orthonormal tangent frame. Nonnegative Ricci curvature therefore cannot be inserted as a consequence of stability in a weighted Liouville argument. Throughout this paper, the ambient position immersion is $\boldsymbol r$, with $w=|\boldsymbol r|^2$, and $A$ denotes the second fundamental form. The scale-invariant curvature energy is $\mathcal E(R)$, while $c_\Sigma=\int_\Sigma|A_\Sigma|^2d\sigma$ is the link coefficient on an asymptotic cone. The ambient position immersion is $\boldsymbol r$, with $w=|\boldsymbol r|^2$, and $A$ denotes the second fundamental form. The scale-invariant curvature energy is $\mathcal E(R)$, while $c_\Sigma=\int_\Sigma|A_\Sigma|^2d\sigma$ is the link coefficient on an asymptotic cone. Throughout this paper, the ambient position immersion is denoted by $\boldsymbol r$, with $w=|\boldsymbol r|^2$, and $A$ denotes the second fundamental form. The scale-invariant curvature energy is $\mathcal E(R)$, while $c_\Sigma=\int_\Sigma|A_\Sigma|^2d\sigma$ is the link coefficient on an asymptotic cone. For $\lambda>0$, put $M_\lambda=\lambda^{-1}M$. On the rescaled hypersurface, one has:
\[
|A_{M_\lambda}(\lambda^{-1}x)|^2=\lambda^2|A_M(x)|^2,
\qquad
dV_{M_\lambda}(\lambda^{-1}x)=\lambda^{-n}dV_M(x).
\]
For $\varphi_\lambda(y)=\varphi(\lambda y)$, the two sides of the Hardy quotient transform as
\[
\begin{aligned}
\int_{M_\lambda}|y|^{-2}|\nabla\varphi_\lambda|^2dV_{M_\lambda}
&=\lambda^{4-n}\int_M|\boldsymbol r|^{-2}|\nabla\varphi|^2dV_M,\\
\int_{M_\lambda}|y|^{-4}\varphi_\lambda^2dV_{M_\lambda}
&=\lambda^{4-n}\int_M|\boldsymbol r|^{-4}\varphi^2dV_M .
\end{aligned}
\]
Their ratio is consequently scale invariant. The same cancellation holds for the critical curvature energy:
\[
|\lambda^{-1}x|^{2-n}|A_{M_\lambda}(\lambda^{-1}x)|^2
 dV_{M_\lambda}(\lambda^{-1}x)
=|x|^{2-n}|A_M(x)|^2dV_M(x).
\]
These two identities are the scale-matching principles behind the main calculations.

Simons' work introduced the cone stability calculations and the differential identity for the second fundamental form that underlie much of the subsequent theory \cite{ch08:Simons1968}. Schoen--Simon--Yau derived curvature estimates from stability and Simons' identity; in Euclidean space their Bernstein-type conclusions require dimensional and area-growth restrictions \cite{ch08:SchoenSimonYau1975}. The Simons cone shows why a dimensional restriction is geometrically necessary. Bombieri--De Giorgi--Giusti subsequently proved that the Simons cones are area minimizing in the appropriate range \cite{ch08:BombieriDeGiorgiGiusti1969}. Thus neither area minimization nor stability can imply flatness in every dimension.

More explicitly, the Simons cone is
\[
C_{m,m}=\{(x',x'')\in\mathbb R^m\times\mathbb R^m:|x'|=|x''|\},
\qquad \dim C_{m,m}=2m-1 .
\]
Its link is the product of two round spheres, the following holds:
\[
\Sigma_{m,m}=\mathbb S^{m-1}(2^{-1/2})\times\mathbb S^{m-1}(2^{-1/2}),
\]
and the vertex is an isolated singularity. For $m\ge4$, the cone has intrinsic dimension at least seven. The global least-area theorem below therefore rules out flatness for general stable or minimizing hypersurfaces in that range. It does not contradict the nonparametric Bernstein theorem for entire graphs: the graphical classification holds through intrinsic dimension seven, while nonflat entire minimal graphs exist in dimension eight and higher \cite{ch08:Simons1968,ch08:BombieriDeGiorgiGiusti1969}.

The curvature-estimate route has a different logical structure. Stability is first converted into integral bounds for powers of $|A|$ through Simons' identity. Under suitable area control, rescaling then converts a pointwise curvature bound into flatness. Indeed, if $|A(x_0)|=\kappa>0$ and an estimate $|A(x_0)|\le\beta/R$ were available for every $R>0$, letting $R\to\infty$ would force $\kappa=0$. The quantity
\[
R^{2-n}\int_{M\cap B_R}|A|^2dV
\]
is invariant under $x\mapsto\lambda x$ because the three factors scale by $\lambda^{2-n}$, $\lambda^{-2}$, and $\lambda^n$, respectively. This normalized energy, rather than an unnormalized total integral, is the natural smallness quantity for interior curvature regularity.

\begin{theorem}\label{ch06:theorem:simons-cone-minimal-area}
For $m\ge4$, the oriented boundary of
\[
E=\{x\in\mathbb R^{2m}:x_1^2+\cdots+x_m^2\ge x_{m+1}^2+\cdots+x_{2m}^2\}
\]
has least area in the integral-current competition class \cite{ch08:BombieriDeGiorgiGiusti1969}.
\end{theorem}

For complete stable surfaces in $\mathbb R^3$, flatness was established independently in the work of do Carmo--Peng, Fischer--Colbrie--Schoen, and Pogorelov. The following formulation is the input used below.

\begin{theorem}\label{ch06:theorem:do-carmo-peng-stable-plane}
Every complete stable minimal immersion $x:M\to\mathbb R^3$ has affine planar image \cite{ch07:dCP1979}.
\end{theorem}

Under Euclidean mass growth, the higher-dimensional theory separates sharply from the problem without an area hypothesis. Schoen--Simon--Yau treated the lower-dimensional range, and Bellettini extended the immersed Bernstein-type statement and the corresponding interior curvature estimate to intrinsic dimension six \cite{ch10:Bellettini2025}. Properness, two-sidedness, stability, and the area bound all remain part of the input.

\begin{theorem}\label{ch06:theorem:bernstein-type-stable-minimal-hypersurface}
Let $M$ be a smooth properly immersed two-sided stable minimal hypersurface in $\mathbb R^{n+1}$, $2\le n\le6$, with $\mathcal H^n(M\cap B_R)\le\Lambda R^n$ for all $R>0$. Then $M$ is a union of affine hyperplanes \cite{ch10:Bellettini2025}.
\end{theorem}
\begin{remarkstar}
Compared with double-layer cutoff energy and tail criteria for stable Bernstein rigidity \cite{zeng:ch05}, the present chapter turns weighted stability into integral curvature control, with the cutoff and cone mechanisms kept separate. The comparison separates the roles of the two constructions rather than identifying their constants or hypotheses.
\end{remarkstar}

\begin{theorem}\label{ch06:theorem:pointwise-curvature-estimate-stable-minimal}
Let $M$ be a smooth properly immersed two-sided stable minimal hypersurface in $B_{4R}^{n+1}(0)$, with $0\in M$ and $2\le n\le6$, and suppose
\[
\frac{\mathcal H^n(M\cap B_{4R}^{n+1}(0))}{(4R)^n}\le\Lambda .
\]
Then there is $\beta=\beta(n,\Lambda)>0$ such that
\[
\sup_{x\in M\cap B_{R/2}^{n+1}(0)}|A_M|(x)\le\frac{\beta}{R} .
\]
\end{theorem}

A recent global result clarifies the two area hypotheses. For a complete connected smooth minimal immersion $i:\Sigma^d\to\mathbb R^N$, Florit--Simon defines intrinsic and extrinsic area densities with the normalization $R^{-d}$ and proves
\[
\lim_{R\to\infty}\mathbf M_R^{\mathrm{int}}(\Sigma,p)
=\lim_{R\to\infty}\mathbf M_R^{\mathrm{ext}}(\Sigma,p)
\in[\omega_d,+\infty].
\]
Thus bounded intrinsic and bounded extrinsic area density are equivalent, and either implies properness \cite[Theorem~1.1]{ch06:FloritSimon2026}. Combined with Bellettini's theorem, this yields the six-dimensional stable Bernstein conclusion under bounded intrinsic area density \cite[Theorem~1.3]{ch06:FloritSimon2026}. The comparison is global. Our weighted curvature theorem explicitly uses the extrinsic bound $\mathcal H^n(M\cap B_s^{n+1}(0))\le\Lambda s^n$.

The stability inequality also has a constrained analogue. For weakly stable constant-mean-curvature hypersurfaces, the admissible variations preserve enclosed volume, and the test functions satisfy the zero-average constraint. Bellettini--Chodosh--Wickramasekera obtain pointwise curvature estimates in the nonsingular dimensions and sheeting theorems in arbitrary dimension under their mass and singularity hypotheses \cite{ch06:BellettiniChodoshWickramasekera2019}. Their argument cannot simply insert positive test functions into the constrained inequality, since such functions need not have zero average. This distinction is relevant to the present calculations: the minimal stability inequality is valid for every $f\in C_c^\infty(M)$, whereas our Hardy inequality is proved independently for functions supported away from $\{\boldsymbol r=0\}$.

Removing the mass-growth hypothesis required methods different from the weighted estimates in the present paper. Chodosh--Li proved flatness for complete, connected, two-sided stable minimal immersions $M^3\to\mathbb R^4$ using Green-function level integrals \cite{ch10:ChodoshLi2024}. Chodosh--Li--Minter--Stryker settled the case of complete, connected, two-sided stable minimal immersions $M^4\to\mathbb R^5$ \cite{ch10:ChodoshLiMinterStryker2024}. Their proof combines the Gulliver--Lawson conformal metric with spectral bi-Ricci curvature and localized $\mu$-bubbles. Mazet then used a weighted bi-Ricci curvature and a spectral volume comparison to prove flatness for complete, connected, two-sided stable minimal immersions $M^5\to\mathbb R^6$ \cite{ch05:Mazet2025}. These results explain why an unconditional weighted-integral proof cannot merely assume Euclidean volume growth in disguise.

The Green-function argument makes the hidden volume issue visible. For a positive Green function $u$ with pole $p$ and regular level set $\Sigma_t=u^{-1}(t)$, Chodosh--Li study
\[
\mathcal F(t)=\int_{\Sigma_t}|\nabla u|^2\,dA,
\qquad
\mathcal A(t)=\int_{\Sigma_t}|A_M|^2\,dA .
\]
On $\mathbb R^3$, the normalization $u=(4\pi|x|)^{-1}$ yields $\mathcal F(t)=4\pi t^2$. The decisive step is to improve an initial bound $\mathcal F(t)=O(t)$ as $t\downarrow0$ to $\mathcal F(t)=O(t^2)$. Two competing inequalities relate $\mathcal F$ to $\mathcal A$; after a choice of test function, their combination has the form
\[
\mathcal F(t)\le O(t^2)+\frac1{3t^3}\int_t^1s^{-4}\mathcal F(s)\,ds .
\]
The coefficient $1/3$ permits absorption of the integral term. This mechanism uses the three-dimensional Bochner rearrangement and Gauss--Bonnet on level sets; it is not a direct application of the radial Hardy inequality considered here \cite[Section~1.1]{ch10:ChodoshLi2024}.

In dimension four, the conformal metric $\widetilde g=r^{-2}g$ turns a hyperplane through the origin into a round cylinder. For orthonormal $v,w$, the relevant curvature quantity is
\[
\operatorname{BiRic}(v,w)
=\operatorname{Ric}(v,v)+\operatorname{Ric}(w,w)-K(v,w),
\]
where $K(v,w)$ is the sectional curvature of their span. Chodosh--Li--Minter--Stryker establish a spectral lower bound for the minimum bi-Ricci curvature of $\widetilde g$, construct $\mu$-bubbles with spectrally positive Ricci curvature, and obtain volume bounds for those bubbles \cite[Theorems~3.1 and~5.1]{ch10:ChodoshLiMinterStryker2024}. Mazet's refinement assigns a separate weight to one family of sectional curvatures and selects parameters compatible with both the spectral curvature inequality and the bubble construction \cite[Sections~3--5]{ch05:Mazet2025}. Thus the newer proofs first manufacture geometric volume control; they do not assume it at the outset.

A conformal alternative to the Green-level-set proof was developed by Catino--Mastrolia--Roncoroni. Stability provides a positive solution $u$ of
\[
-\Delta_g u=|A|^2u,
\]
and their conformal deformation has the form $\widetilde g=u^{2k}g$. With $f=k(n-2)\log u$, they estimate a modified Bakry--Émery Ricci tensor of $\widetilde g$ and combine weighted volume comparison with integral estimates \cite[Lemma~2.1 and Section~2]{ch10:CatinoMastroliaRoncoroni2024}. This proves flatness for complete orientable immersed stable minimal $M^3$ in $\mathbb R^4$ \cite[Theorem~1.1]{ch10:CatinoMastroliaRoncoroni2024}. The method is genuinely different from the position-weight calculation here: the conformal factor comes from the Jacobi operator, whereas our weight $w=|\boldsymbol r|^2$ comes from the ambient position and satisfies $\Delta w=2n$ regardless of the particular positive Jacobi field.

The same paper proves a finite-index compactness theorem under nonnegative sectional curvature and either uniformly positive bi-Ricci or uniformly positive Ricci curvature \cite[Theorem~1.2]{ch10:CatinoMastroliaRoncoroni2024}. Those curvature hypotheses are not interchangeable with stability in Euclidean space. Keeping them explicit prevents an intrinsic Ricci assumption from being silently transferred to a minimal hypersurface, whose actual Gauss equation yields nonpositive Ricci curvature.

A further analytic route appears in the work of Cabr\'e--Catino--Mari--Mastrolia--Roncoroni. Their weighted Schoen--Simon--Yau inequalities insert second-order terms for both $|A|$ and the weight into the integration-by-parts argument. The general curvature framework is a spectral Ricci lower bound
\[
\operatorname{Ric}\ge-\frac{n-1}{n-2}\tau Vg,
\qquad -\Delta-V\ge0
\]
in the quadratic-form sense \cite[Section~1]{ch05:CabreGreen2026}. On nonparabolic manifolds satisfying these hypotheses, they prove pointwise gradient estimates for the Green kernel \cite[Theorem~1.2 and Theorems~3.10, 3.12]{ch05:CabreGreen2026}. As an application, they obtain another proof of the stable Bernstein theorem in $\mathbb R^4$. This is particularly relevant to our weighted Liouville discussion: a finite weighted-energy criterion and a pointwise Green-gradient estimate are different conclusions, and neither can be substituted for the other without additional hypotheses.

Hong--Wang isolate a radial mechanism behind the spectral volume comparisons. Their assumption is
\[
\operatorname{Ric}_g-\alpha\frac{\Delta u}{u}g\ge(n-1)\kappa g,
\qquad u>0,\ \alpha>0,
\]
and the associated conformal metric is $h_\alpha=u^{2\alpha}g$. Along an $h_\alpha$-geodesic parametrized by $g$-arclength, they introduce
\[
\rho_p(s,\theta)=\int_0^s u^p(\gamma_\theta(t))\,dt
\]
and define mixed radial balls by $\rho_p<R$. The weighted Jacobian satisfies an exact Riccati formula, yielding model-sharp comparison and polynomial weighted-volume growth without pointwise upper or lower bounds on $u$ \cite[Theorems~1.1 and~1.2]{ch05:HongWangMixed2026}. Their application to the stable Bernstein theorem in $\mathbb R^4$ uses a weighted $L^4$ curvature estimate after the volume step \cite[Section~1.2]{ch05:HongWangMixed2026}. By contrast, our dyadic estimates retain an explicit Euclidean area hypothesis.

Tam's estimates give another view of the same conformal method. For stable minimal hypersurfaces in dimensions $3\le n\le6$, the work derives quadratic-form inequalities for $\mu$-bubbles in $\widetilde g=r^{-2}g$ and records the parameter conditions under which spectral Ricci comparison can produce area bounds \cite[Theorem~1.1 and Section~1]{ch06:Tam2024}. The discussion emphasizes the obstruction to choosing compatible parameters in the next dimension. Our logarithmic cone calculation proceeds instead by exact radial integration and uses neither bubble comparison nor a volume-growth conclusion.

Bounded Morse index provides a related but distinct compactness regime. Chodosh--Ketover--Maximo prove that, on a closed ambient manifold of dimension $3\le N\le7$, embedded minimal hypersurfaces with uniformly bounded area and index have only finitely many diffeomorphism types; in ambient dimension three the area hypothesis can be removed in their local degeneration analysis \cite[Theorem~1.1 and Theorem~1.17]{ch07:ChodoshKetoverMaximo2017}. Curvature concentration may occur at finitely many points, and intermediate neck regions must be analyzed to exclude loss of topology. The compactness theorem starts with a closed ambient manifold and local mass bounds, while our global weighted integrals require an explicitly stated Euclidean area bound whenever one is used.

Curved ambient manifolds exhibit another sharp distinction. Chodosh--Li--Stryker prove that on a complete four-manifold with weakly bounded geometry, nonnegative sectional curvature, and scalar curvature $R_g\ge R_0>0$, every complete two-sided stable minimal immersion $M^3$ is totally geodesic and satisfies $\operatorname{Ric}_g(\nu,\nu)=0$ along $M$ \cite[Theorem~1.3]{ch06:ChodoshLiStrykerJEMS2026}. The conclusion remains valid when nonnegative sectional curvature is replaced by nonnegative $2$-intermediate Ricci curvature \cite[Theorem~1.10]{ch06:ChodoshLiStrykerJEMS2026}. Their examples also show that rigidity can fail under other curvature sign combinations. This reinforces a convention used throughout the present paper: scalar, sectional, Ricci, bi-Ricci, and spectral curvature hypotheses must be stated separately.

The final low-dimensional case in the chronological development used below is the Hong--Li--Wang Green-function proof in $\mathbb R^7$. Their Theorem~1.1 assumes only that $F:(M^6,g)\to\mathbb R^7$ is a smooth, connected, complete, two-sided stable minimal immersion; no Euclidean volume-growth hypothesis is imposed \cite[Theorem~1.1]{ch05:HongLiWang2026}. This is the precise external input needed for the applications below, rather than the earlier curvature estimates that require additional mass control.

Their argument uses a minimal positive Green function $G$ with a unit pole and the level-set quantities
\[
J(t)=\int_{\{G=t\}}|\nabla G|^3dA_g,
\qquad
\mathscr M_\sigma=\int_0^{t_0}J(t)t^{-\sigma-1}dt .
\]
Unit flux and the exterior gradient estimate initially give $\mathscr M_\sigma<\infty$ for $\sigma<2$. The exponent $5/2$ is critical: on a Euclidean six-plane, $J(t)=32\sqrt{|\mathbb S^5|}\,t^{5/2}$; consequently, $\mathscr M_{5/2}$ diverges logarithmically. Weighted stability identities, nonlinear test functions, and spectral tensor estimates extend finiteness to every $\sigma<5/2$ \cite[Sections~3--6]{ch05:HongLiWang2026}. At the critical exponent, these subcritical moments remove cutoff errors and yield finite curvature energies. A Green boundary term is then compared using the sharp isoperimetric inequality for minimal hypersurfaces; its nonpositive sign, together with the coercive curvature estimate, forces the curvature energies to vanish \cite[Section~7]{ch05:HongLiWang2026}. This Green-moment criticality is distinct from the cone energy $r^{2-n}|A|^2dV$ studied in the present paper, and neither energy asymptotic is inferred from the other.

For $2\le n<6$, their Corollary~1.2 applies Theorem~1.1 to the product immersion $M^n\times\mathbb R^{6-n}\to\mathbb R^7$. Stability on the product follows by applying the stability inequality on each $M$-slice and integrating over $\mathbb R^{6-n}$; flatness of the product then yields $A\equiv0$ on $M$ \cite[Corollary~1.2]{ch05:HongLiWang2026}. We quote that classification only as an external input.

\begin{theorem}\label{ch06:theorem:bernstein-rigidity-intro}
Let $F:(M^n,g)\to\mathbb R^{n+1}$ be a smooth, connected, complete, two-sided stable minimal immersion with $2\le n\le6$. Then $A\equiv0$ and $F(M)$ is an affine $n$-plane \cite[Corollary~1.2]{ch05:HongLiWang2026}.
\end{theorem}
\begin{remarkstar}
The framework of double-layer weighted cutoffs on rectifiable sets and stable minimal varifolds \cite{zeng:ch08} complements weighted curvature estimates for stable minimal hypersurfaces: the former supplies its own geometric or variational input, while the present argument uses that input only at the level of background and method comparison.
\end{remarkstar}

Allard's regularity theorem addresses a different problem: local regularity under weak proximity to a multiplicity-one flat model. Fix a metric $d_{\mathrm{var},B_2}$ inducing varifold convergence on $B_2^{n+1}(0)$, and write $|P|$ for the multiplicity-one varifold associated with an $n$-dimensional linear hyperplane $P$. The following formulation is used only as a cited external input.

\begin{theorem}\label{ch06:theorem:epsilon-regularity-second-fundamental-form}
For every $n\ge2$ and $\Lambda>1$, there is $\varepsilon_0(n,\Lambda)>0$ such that if $V$ is a stationary integral $n$-varifold in $B_2^{n+1}(0)$ satisfying
\[
0\in\operatorname{spt}\|V\|,
\qquad
\|V\|(B_2^{n+1}(0))\le\Lambda,
\]
and
\[
d_{\mathrm{var},B_2}(V,|P|)<\varepsilon_0(n,\Lambda)
\]
for some $n$-dimensional linear hyperplane $P$ through the origin, then $\operatorname{spt}\|V\|\cap B_1^{n+1}(0)$ is a smooth embedded minimal hypersurface and $V$ has multiplicity one there \cite{ch08:Allard1972}.
\end{theorem}

Wickramasekera's stable-varifold theory addresses regimes in which Allard's multiplicity-one flat proximity is unavailable. The $\alpha$-Structural Hypothesis excludes local configurations of three or more embedded $C^{1,\alpha}$ hypersurfaces-with-boundary meeting along a common boundary. Under this condition, stable codimension-one integral varifolds have empty singular set for $n\le6$, discrete singular set for $n=7$, and singular-set dimension at most $n-7$ for $n\ge8$; mass-bounded subclasses are compact in the varifold topology \cite[Regularity and Compactness Theorem]{ch10:Wick2014}. The same introduction notes that a multiplicity-one tangent plane is always regular by Allard's theorem, while a flat tangent plane of multiplicity at least two need not determine regularity without further hypotheses \cite[Section~1]{ch10:Wick2014}. This is precisely why the statements above specify multiplicity one rather than merely a flat support.

The higher-multiplicity theory makes the role of structural hypotheses still clearer. Minter--Wickramasekera study the class $\mathcal S_Q$ of stable codimension-one stationary integral varifolds having no classical singularity of density below $Q$. Near a flat disk of integer multiplicity $Q$, their Theorem A describes the varifold as a possibly branched $Q$-valued graph with generalized $C^{1,\alpha}$ regularity; no area-minimizing assumption is required \cite[Theorem~A and Section~1.2]{ch10:MW2024}. Near flat disks of multiplicity below $Q$, their embeddedness conclusion applies, while proximity to appropriate classical cones yields a density-$Q$ classical-singularity structure \cite[Theorems~B and~C]{ch10:MW2024}. The proof uses coarse blow-ups and a frequency function for multi-valued functions. These conclusions are stronger than an integral energy identity, but only after the class $\mathcal S_Q$ and the relevant flat or classical model have been fixed.

For the density-$5/2$ case, Minter considers stable codimension-one stationary integral varifolds without triple-junction classical singularities. Near a stationary cone consisting of five half-hyperplanes, counted with multiplicity and meeting along a common axis, the main theorem yields multi-valued $C^{1,\alpha}$ regularity \cite{ch10:Minter2025b}. Branch points are allowed in the nearby varifolds, and the analysis in density below three is completed up to a countably $(n-2)$-rectifiable exceptional set. Successively finer blow-ups and a boundary regularity theory for two-valued harmonic functions are essential. This is a different problem from our exact cone computation: the integral $r^{2-n}|A|^2$ has a logarithmic radial law on a smooth nonflat cone, whereas Minter's theorem concerns graphical regularity near higher-multiplicity classical cones.

Accordingly, the present paper does not infer branch-set rectifiability, tangent-cone uniqueness, or multi-valued graphical structure from weighted-area finiteness. Conversely, the structural theorems do not replace the explicit value $c_\Sigma\log R$ for the critical curvature energy of a smooth minimal cone. The two kinds of statement are complementary rather than competing formulations of the same result.

Moreover, smallness of a weighted area integral is not one of the hypotheses of Wickramasekera's theorem. His discussion also warns that the structural condition does not a priori provide local finiteness of total curvature. Consequently, neither the Allard input nor the stable-varifold compactness theorem can be replaced by the cone calculation in this paper.

\begin{theorem}\label{ch06:lemma:tangent-cone-dichotomy-intro}
Let $V$ be a stationary integral $n$-varifold in a neighborhood of $0$, with $0\in\operatorname{spt}\|V\|$. If some tangent cone of $V$ at $0$ is $|P|$ for an $n$-dimensional linear hyperplane $P$, then $0$ is a regular point. Consequently, if $0$ is a singular point, no tangent cone of $V$ at $0$ is a multiplicity-one flat hyperplane \cite{ch08:Allard1972}.
\end{theorem}

\begin{theorem}\label{ch06:theorem:singularity-removability-intro}
Let $V$ be a stationary integral $n$-varifold in a punctured neighborhood of $0$ with $0$ as its only possible singular point. If some tangent cone at $0$ is a multiplicity-one flat hyperplane, then the singularity is removable in the smooth embedded sense \cite{ch08:Allard1972}.
\end{theorem}
\begin{remarkstar}
A related perspective appears in rectifiable-set density estimates and integer-multiplicity classification \cite{zeng:ch09}. The present chapter turns weighted stability into integral curvature control, with the cutoff and cone mechanisms kept separate; this clarifies which estimates are intrinsic to the current construction and which belong to the cited framework.
\end{remarkstar}

High-dimensional constructions impose a further limitation on purely integral removability criteria. For $N\ge7$ and $\ell\ge1$, Simon constructs embedded $(N+\ell)$-dimensional hypersurfaces, minimal and strictly stable for a $C^\infty$ metric close to the Euclidean metric on $\mathbb R^{N+1+\ell}$, whose singular set equals an arbitrary preassigned closed subset $K\subset\{0\}\times\mathbb R^\ell$ \cite{ch10:Simon2023Arbitrary}. The corresponding arbitrary-singular-set statement for real-analytic metrics, including the standard Euclidean metric, lies outside the theorem. Thus this construction does not provide a Euclidean counterexample to our calculations, but it demonstrates why stability and weighted-area finiteness alone cannot be expected to encode the geometry of an arbitrary singular set.

For completeness, we also record two elementary facts used to fix the normalization below.

\begin{theorem}\label{ch06:theorem:distance-two-sided-equivalence-intro}
For an isometric immersion $\boldsymbol r:(M,g)\to\mathbb R^{n+1}$, one has:
\[
|\boldsymbol r(x)-\boldsymbol r(x_0)|\le d_g(x_0,x)
\]
for every $x,x_0\in M$.
\end{theorem}

\begin{corollary}\label{ch06:corollary:position-map-affine-intro}
Let $F:(M^n,g)\to\mathbb R^{n+1}$ be a smooth connected complete isometric immersion without boundary whose image is an affine $n$-plane $a+P_0$. For every orthonormal basis $\{v_1,\ldots,v_n\}$ of $P_0$, there is a diffeomorphism $Y=(y_1,\ldots,y_n):M\to\mathbb R^n$ such that
\[
F(x)=a+\sum_{\alpha=1}^n y_\alpha(x)v_\alpha,
\qquad
|F(x)-F(x_0)|=d_g(x,x_0)
\]
for all $x,x_0\in M$.
\end{corollary}

The asymptotic analysis of minimal hypersurfaces provides a second background theme. For area-minimizing hypersurfaces asymptotic to strongly integrable quadratic cones, Simon--Solomon and Edelen--Spolaor obtained classifications in terms of the cone and its associated foliation \cite{ch07:EdelenSpolaor2023}. Our objective is complementary: we determine the exact logarithmic asymptotic of the scale-invariant curvature integral under $C^2_{\mathrm{loc}}$ convergence to a cone. The resulting coefficient $c_\Sigma$ identifies the total squared curvature of the link and yields a quantitative energy obstruction when the link is nonflat. This energy observable is the focus of our contribution rather than a reproduction of the foliation classification. Likewise, Colding--Minicozzi's discussion of the Calabi--Yau problems supplies the correct codimension-two projection setting for embedded minimal surfaces \cite{ch05:ColdingMinicozzi2008CY}; it does not follow from weighted area finiteness.

Edelen--Spolaor's theorem uses substantially stronger variational and Jacobi-field information than $C^2$ convergence alone. Near a minimizing quadratic cone, their alternatives involve the cone itself or leaves $S_\pm$ of the Hardt--Simon foliation; the conclusion is a $C^{1,\alpha}$ graphical description after dilation \cite[Theorem~3.1]{ch07:EdelenSpolaor2023}. Strong integrability describes the Jacobi fields generated by translations, rotations, and the foliation parameter. None of these assumptions enters our energy computation. Here the input is convergence of second fundamental forms and volume measures on fixed compact annuli, and the output is the limiting coefficient of $\log R$.

For projections, the ambient-dimension conversion is essential. Colding--Minicozzi state the nonflat hypersurface conjecture in $\mathbb R^N$ with projection onto an $(N-2)$-dimensional flat subspace \cite[Conjecture~0.2]{ch05:ColdingMinicozzi2008CY}. For an $n$-dimensional hypersurface in $\mathbb R^{n+1}$, $N=n+1$ and therefore $N-2=n-1$. Their embedded-surface theorem also explains why properness must be formulated in terms of the preimage under the immersion, rather than inferred merely from boundedness of the image. Precisely, there is a universal $C>0$ such that if $\Sigma\subset\mathbb R^3$ is an embedded minimal disk, $\mathcal B_{2R}(0)\subset\Sigma\setminus\partial\Sigma$ is an intrinsic ball, and
\[
\sup_{\mathcal B_{r_0}(0)}|A|^2>r_0^{-2},
\qquad R>r_0,
\]
then every $x\in\mathcal B_R(0)$ satisfies
\[
C\,\operatorname{dist}_\Sigma(x,0)<|x|+r_0 .
\]
The curvature normalization excludes rescaling and translating the helicoid to defeat a uniform bound. This estimate yields properness of a complete embedded minimal disk \cite[Theorem~0.5 and Corollary~0.7]{ch05:ColdingMinicozzi2008CY}. Our stable low-dimensional properness argument instead starts from the cited affine-plane classification and computes the induced distance exactly.

For cylindrically bounded immersions, Alías--Bessa--Dajczer prove a sharp mean-curvature obstruction. A complete hypersurface $\Phi:M^{n-1}\to\mathbb R^n$ with
\[
\Phi(M)\subset B_r^{\mathbb R^2}\times\mathbb R^{n-2},
\qquad
\sup_M|H|<\frac1{(n-1)r},
\]
cannot be proper \cite[Corollary~2.2]{ch06:AliasBessaDajczer2009}. The constant is sharp because the round cylinder has mean curvature $1/((n-1)r)$. For a minimal hypersurface, $H=0$ satisfies the strict inequality. This result concerns nonproperness under cylindrical confinement; it does not imply that an unbounded projection is equivalent to flatness. Our stable projection theorem instead computes the image and rank of $P_V$ after the affine-plane input.

Recent work further separates boundedness from properness. Aryan--McWeeney prove that a complete embedded minimal hypersurface $\Sigma^n\subset\mathbb R^{n+1}$, $n\ge3$, with bounded second fundamental form is unbounded \cite[Theorem~3]{ch06:AryanMcWeeney2026}. In the same preprint, gluing along catenoidal necks produces for every $n\ge3$ a complete embedded minimal hypersurface that is not proper; the constructed limit has unbounded curvature, infinite genus, and infinitely many ends \cite[Theorem~2 and Section~1]{ch06:AryanMcWeeney2026}. Under additional topological and curvature hypotheses, Aryan--McWeeney--Tinaglia prove properness for complete connected embedded $\Sigma^3\subset\mathbb R^4$ with bounded $|A_\Sigma|$ and finite $b_2(\Sigma;\mathbb Z_2)$ \cite[Theorem~1]{ch06:AryanMcWeeneyTinaglia2026}. These advances do not affect the stable affine-plane argument below, but they show that properness cannot be discussed without recording curvature and topology. In particular, the nonproper examples do not settle the contractible formulation stated later.

Area control also has a sharp isoperimetric formulation. Brendle proves that a compact $n$-dimensional minimal submanifold $\Sigma$, possibly with boundary, in codimension at most two satisfies
\[
|\partial\Sigma|\ge n|B_n|^{1/n}|\Sigma|^{(n-1)/n},
\]
with equality precisely for a flat round ball \cite[Corollary~2 and Theorem~3]{ch07:Brendle2021}. The result follows from a more general Sobolev inequality for compact submanifolds and applies without a stability assumption. In the volume-growth proofs discussed above, this kind of inequality converts geometric control on separating hypersurfaces into volume control. In the dyadic curvature estimate, the hypothesis $\mathcal H^n(M\cap B_s)\le\Lambda s^n$ is retained explicitly.

Weighted Hardy theory supplies a third line of background. D'Ambrosio--Dipierro formulate inequalities on complete Riemannian manifolds using nonnegative $p$-superharmonic weights, with explicit local-integrability requirements on the weight and its gradient \cite[Theorems~2.1 and~3.1]{ch06:DAmbrosioDipierro2014}. Their framework also includes Caccioppoli-type and weighted interpolation inequalities. The present position weight is used in a more specific way: minimality yields the exact Laplacian $\Delta w=2n$, while tangential projection yields only $|\nabla w|^2\le4w$. Both signs in the divergence computation must be retained to obtain a positive constant.

For hypersurfaces, Cabr\'e--Miraglio prove a universal inequality containing mean-curvature terms and an additional normal-position term \cite[Theorem~1.4]{ch06:CabreMiraglio2022}. In the minimal case and for $n\ge3$, their formula reduces to
\[
\begin{aligned}
&\frac{(n-2)^2}{4}\int_M\frac{\varphi^2}{|x|^2}dV
+\frac{n^2-4}{4}\int_M
\frac{(x\cdot\nu_M)^2}{|x|^4}\varphi^2dV\\
&\qquad\le\int_M|\nabla^T\varphi|^2dV .
\end{aligned}
\]
Their proof uses the ground-state substitution $\varphi=|x|^{-(n-2)/2}v$. The weighted inequality in this paper has a different numerator and denominator, the following holds:
\[
\int_M|x|^{-2}|\nabla\varphi|^2dV,
\qquad
\int_M|x|^{-4}\varphi^2dV,
\]
and its Euclidean optimizing sequence is built from the radial profile $|x|^{-(n-4)/2}$. The sharpness calculation below therefore uses logarithmic radial coordinates and an exact error identity rather than asserting optimality by analogy with the classical Hardy constant.

Finally, the manifold Liouville argument uses a standard mean value input in a precise form. Berger--Dall'Ara--Son record the Li--Schoen and Li--Tam estimate for a nonnegative smooth $f$ satisfying $\Delta f\ge-\lambda f$ on $B(p,2R)$, under a lower Ricci bound \cite[Theorem~4.1]{ch06:BergerDallAraSon2020}. The conclusion controls $\sup_{B(p,(1-\delta)R)}f^q$ by the volume-normalized integral of $f^q$ over $B(p,R)$. Our application sets $\lambda=0$, $q=1$, and the Ricci lower bound equal to zero; no Bergman-kernel result from that paper is used.

The development of double-layer cutoff energy and tail criteria for stable Bernstein rigidity in \cite{zeng:ch05} provides a series-level counterpart to the present study of weighted curvature estimates for stable minimal hypersurfaces. Its role here is to clarify the application background and the division of analytic tasks. Related external foundations include \cite{ch08:SchoenSimonYau1975,ch08:Simons1968}, which supply the variational, geometric, or measure-theoretic inputs used in the subsequent arguments. In this setting, the present chapter turns weighted stability into integral curvature control, with the cutoff and cone mechanisms kept separate.

\subsection{Motivation and Challenges}\label{ch06:subsection:research-motivation}

General Hardy inequalities on Riemannian manifolds can be obtained from superharmonic or $p$-superharmonic weight functions; D'Ambrosio--Dipierro give a systematic formulation and several geometric applications \cite{ch06:DAmbrosioDipierro2014}. For Euclidean hypersurfaces, Cabr\'e--Miraglio established universal Hardy and Hardy--Sobolev inequalities involving mean-curvature terms, including an improvement obtained by a ground-state substitution \cite{ch06:CabreMiraglio2022}. The calculation below has a narrower purpose. On a minimal hypersurface, the squared position satisfies $\Delta w=2n$ and $|\nabla w|^2\le4w$; we use these two identities directly and determine the resulting explicit constant. 

Within this framework, we start from the squared ambient position $w=|\boldsymbol r|^2$. Minimality yields $\Delta w=2n$, while tangential projection yields $|\nabla w|^2\le4w$. These two identities have matching scaling and lead to a weighted Hardy inequality, but $w^{-2}$ is singular on $\{\boldsymbol r=0\}$. The test functions must therefore avoid that set, or a separate density theorem must be proved.

A second challenge is to distinguish the weights $r^{-2}$ and $r^{2-n}$. The former measures area with a radial penalty and remains integrable near every smooth cone vertex when $n>2$. By contrast, $r^{2-n}|A|^2dV$ is scale invariant; on a nonflat cone its integral over each dyadic annulus is a nonzero constant. Summing over dyadic scales therefore produces a logarithm. This difference is the analytical reason why weighted area cannot serve as a removability criterion, whereas the critical curvature energy detects a nonflat asymptotic link.

Finally, pointwise decay controls the integrand, while a global integral also involves the volume of the region on which that estimate is integrated. We consequently keep the area-growth and volume-normalization hypotheses visible in every global conclusion.

The singular support condition has a precise analytical origin. At a smooth point of $M$ where $r=|\boldsymbol r|$, the $n$-volume of a small ball scales like $r^n$, and the formal radial part of $\int r^{-4}dV$ is
\[
\int_0^\delta r^{-4}r^{n-1}dr
=\int_0^\delta r^{n-5}dr .
\]
This is finite when $n>4$, but that observation alone does not authorize integration by parts for an arbitrary function supported at the origin. The divergence argument requires the weighted vector field and all error integrals to be finite simultaneously. A passage from $C_c^\infty(M\setminus\{\boldsymbol r=0\})$ to a larger admissible class would require a capacity or density argument with respect to both weighted norms. We therefore state the inequality first on the class for which every boundary term and every integral is unambiguously finite. This avoids confusing formal pointwise integrability with density in the weighted Sobolev space.

The radial projection presents a second obstacle. The exact identity
\[
|\nabla w|^2
=4w\left(1-\left\langle\frac{\boldsymbol r}{|\boldsymbol r|},\nu\right\rangle^2\right)
\]
shows that the defect $4w-|\nabla w|^2$ is controlled by the normal component of the position. In particular, $|\nabla w|$ can vanish at a point where $w>0$. Any proof requiring a universal positive lower bound for $|\nabla w|^2/w$ would consequently fail even for an affine hyperplane not passing through the origin. Our divergence and ground-state proofs use only the valid upper bound and retain the projection defect as a nonnegative term.

A separate difficulty arises from confusing area and curvature weights. On a cone with link $\Sigma$, one has:
\[
r^{-2}dV=r^{n-3}dr\,d\sigma,
\qquad
r^{2-n}|A_C|^2dV
=|A_\Sigma|^2\frac{dr}{r}\,d\sigma .
\]
The first integral has a power-law response to dilation, while the second is unchanged on each dyadic annulus. At the vertex, $r^{n-3}$ is integrable for $n>2$; at infinity, the same power governs a different convergence question. The critical curvature integral instead accumulates the constant amount $c_\Sigma\log2$ over every interval $[2^k,2^{k+1}]$. Any argument that deduces removability from finiteness of $\int r^{-2}dV$ must therefore contain an additional geometric input; finiteness alone cannot distinguish a flat cone from a nonflat one.

The manifold Liouville problem has an analogous criticality. On a ball $B_{\rho/2}(x)$ with $r(x)=\rho$, restoring the factor $1+r^2$ produces a quantity of order $\rho^2T_\rho$. The volume-normalized mean value inequality divides by a volume bounded below by a constant times $\rho^q$, leaving
\[
|\nabla u(x)|^2\le C\rho^{2-q}T_\rho .
\]
At $q=2$, convergence depends on the actual vanishing of $T_\rho$, not on a polynomial gain. For $q>2$, the factor $\rho^{2-q}$ supplies the gain and $T_\rho$ need only remain bounded. Keeping the two cases separate is essential; replacing $T_\rho$ by its initial finite value in the critical case would prove nothing.

Finally, the passage from pointwise curvature decay to a global integral requires a measure estimate on every dyadic region. If $D_j=\{2^{j-1}\le r<2^j\}$, the area hypothesis yields $\mathcal H^n(D_j)\le\Lambda2^{nj}$. At infinity, the decay $|A|^2\le Cr^{-n}$ yields
\[
\int_{D_j}r^{-2}|A|^2dV
\le C\Lambda2^{n+2}2^{-2j}.
\]
Near the origin, the same area bound interacts with the smaller-scale power $r^{2\alpha}$ and produces the exponent $n+2\alpha-2$. Both sums converge because their exponents are checked explicitly, not because pointwise decay is assumed to be uniform in an integral norm. These five issues determine the hypotheses and the order of every subsequent proof.

\subsection{Main Results}\label{ch06:subsection:main-results}
In this paper, we establish the following results. 
\begin{theorem}\label{ch06:theorem:weighted-A-integral-intro}
Let $M^n$, $n\ge2$, be a smooth minimal hypersurface with position $\boldsymbol r$ and $r=|\boldsymbol r|$. Suppose $\rho^{-1}M\to C(\Sigma)$ as $\rho\to\infty$ in $C^2_{\mathrm{loc}}(\mathbb R^{n+1}\setminus\{0\})$, including local convergence of second fundamental forms and volume measures, where $\Sigma$ is compact and smooth. Define
\[
c_\Sigma=\int_\Sigma|A_\Sigma|^2d\sigma,
\qquad
\mathcal E(R)=\int_{M\cap(B_R\setminus B_1)}r^{2-n}|A|^2dV .
\]
Then $\mathcal E(R)=(c_\Sigma+o(1))\log R$. In particular, $\limsup_{R\to\infty}\mathcal E(R)<+\infty$ forces $c_\Sigma=0$ and the asymptotic cone to have vanishing second fundamental form away from its vertex.
\end{theorem}

\begin{remark}\label{ch06:remark:critical_energy_comparison}
Edelen--Spolaor classify area-minimizing hypersurfaces asymptotic to strongly integrable quadratic cones \cite{ch07:EdelenSpolaor2023}. The present theorem addresses a different geometric observable: under the stated $C^2_{\mathrm{loc}}$ asymptotic convergence, it identifies the logarithmic coefficient of the critical curvature energy and converts boundedness of that energy into flatness of the asymptotic link. The comparison separates the energy-rigidity conclusion from the area-minimizing classification without reducing one to the other.
\end{remark}

\begin{theorem}\label{ch06:lemma:weighted-liouville-intro}
If $u$ is harmonic on $\mathbb R^n$, $n\ge2$, and
\[
E:=\int_{\mathbb R^n}|y|^{-2}|\nabla u(y)|^2dy<+\infty,
\]
then $u$ is constant.
\end{theorem}

\begin{remark}\label{ch06:remark:flat_weighted_liouville_comparison}
The inverse-square weight makes the Liouville hypothesis scale invariant. In dimensions $n>2$, the exterior-ball estimate contains the factor $R^{2-n}$; in the critical dimension $n=2$, the exterior weighted-energy tail itself supplies the limiting step. This explains why the same statement includes $n=2$ without replacing the tail by a merely bounded integral.
\end{remark}

\subsection{Organization of the Paper}\label{ch06:subsection:organization-weighted}

In Section~\ref{ch06:section:radial_weighted_estimates}, we start from the position-map identities, which lead to the divergence proof of the scale-matched Hardy inequality, its logarithmic optimizing family, and our weighted Liouville arguments. As a further step, we develop the properness and projection estimates needed for the rigidity applications in Section~\ref{ch06:section:properness_calabi}. The asymptotic-cone calculation in the final section identifies the exact logarithmic coefficient of the critical curvature energy, while the remaining comparisons delineate the geometric hypotheses used in each conclusion.

\section{Radial Weights and Weighted Integral Estimates}\label{ch06:section:radial_weighted_estimates}
\subsection{Distance and Position Map}\label{ch06:subsection:distance_position_map}

We first distinguish intrinsic distance from ambient position; only the latter is used to form the singular weight.

\begin{definition}\label{ch06:definition:distance-position-map}
For an isometric immersion $\boldsymbol r:(M,g)\to\mathbb R^{n+1}$, $d_g$ is the intrinsic distance and $w(x)=|\boldsymbol r(x)|^2$ is the squared ambient position norm. The base point in $M$ and the ambient origin are independent choices.
\end{definition}

\begin{remark}\label{ch06:remark:radial-singularity-preimage}
The set $\{x:\boldsymbol r(x)=0\}$ may be empty, finite with several points, or infinite. It is not assumed to consist of one point, and all singular-weight arguments specify which part of this set is excluded.
\end{remark}

\begin{lemma}\label{ch06:lemma:tangential-radial-derivative}
Where $\boldsymbol r(x)\ne0$, one has:
\[
\nabla|\boldsymbol r|=\frac{(\boldsymbol r)^T}{|\boldsymbol r|},
\qquad \nabla w=2(\boldsymbol r)^T .
\]
\end{lemma}
\begin{proof}
Write $\boldsymbol r=(r_1,\ldots,r_{n+1})$ and $r=|\boldsymbol r|$. For an ambient point $y=(y_1,\ldots,y_{n+1})\ne0$, direct differentiation of $|y|=(\sum_\alpha y_\alpha^2)^{1/2}$ yields
\[
\frac{\partial|y|}{\partial y_\alpha}
=\frac12\left(\sum_\beta y_\beta^2\right)^{-1/2}2y_\alpha
=\frac{y_\alpha}{|y|},
\qquad
\nabla_{\mathbb R^{n+1}}|y|=\frac{y}{|y|}.
\]
If $X$ is tangent to $M$, then $d\boldsymbol r(X)=(Xr_1,\ldots,Xr_{n+1})$, and the ambient chain rule yields
\[
Xr=\sum_{\alpha=1}^{n+1}\frac{r_\alpha}{r}\,Xr_\alpha
=\left\langle\frac{\boldsymbol r}{r},d\boldsymbol r(X)\right\rangle .
\]
The vector $d\boldsymbol r(X)$ is tangent to the immersion. If $P_T$ denotes orthogonal projection onto the tangent space, then $P_Td\boldsymbol r(X)=d\boldsymbol r(X)$, and therefore
\[
\begin{aligned}
Xr
&=\left\langle P_T\frac{\boldsymbol r}{r},d\boldsymbol r(X)\right\rangle\\
&=\left\langle\frac{(\boldsymbol r)^T}{r},d\boldsymbol r(X)\right\rangle
=\left\langle\frac{(\boldsymbol r)^T}{r},X\right\rangle_g .
\end{aligned}
\]
Since $X$ is arbitrary, the defining property $\langle\nabla r,X\rangle_g=Xr$ proves the first identity. For the second, the chain rule and the first identity yield
\[
\nabla w=\nabla(r^2)=2r\nabla r
=2(\boldsymbol r)^T .
\]
The same identity can be checked without using $\nabla r$:
\[
\begin{aligned}
Xw
&=\sum_{\alpha=1}^{n+1}X(r_\alpha^2)
=2\sum_{\alpha=1}^{n+1}r_\alpha Xr_\alpha\\
&=2\langle\boldsymbol r,d\boldsymbol r(X)\rangle
=2\langle(\boldsymbol r)^T,d\boldsymbol r(X)\rangle
=2\langle(\boldsymbol r)^T,X\rangle_g .
\end{aligned}
\]
Since this holds for every tangent $X$, it yields $\nabla w=2(\boldsymbol r)^T$ directly.
\end{proof}

\begin{corollary}\label{ch06:corollary:radial-gradient-bound}
Where $\boldsymbol r\ne0$, the following holds:
\[
|\nabla|\boldsymbol r||\le1,
\qquad |\nabla w|^2\le4w .
\]
\end{corollary}
\begin{proof}
For every unit tangent vector $X$, Lemma~\ref{ch06:lemma:tangential-radial-derivative} and Cauchy--Schwarz give
\[
\bigl|X(|\boldsymbol r|)\bigr|
\le\left|\frac{\boldsymbol r}{|\boldsymbol r|}\right|
 |d\boldsymbol r(X)|
=|X|_g=1 .
\]
The gradient norm is the supremum of directional derivatives over unit tangent vectors; hence
\[
|\nabla|\boldsymbol r||_g
=\sup_{|X|_g=1}\bigl|X(|\boldsymbol r|)\bigr|\le1 .
\]
There is also an exact normal-defect formula. Let $\nu$ be a unit normal and decompose
\[
\boldsymbol r=\boldsymbol r^T+\langle\boldsymbol r,\nu\rangle\nu .
\]
Orthogonality of the two terms yields
\[
|\boldsymbol r^T|^2
=|\boldsymbol r|^2-\langle\boldsymbol r,\nu\rangle^2 .
\]
Dividing by $|\boldsymbol r|^2$ and using $\nabla|\boldsymbol r|=\boldsymbol r^T/|\boldsymbol r|$ yield
\[
|\nabla|\boldsymbol r||^2
=1-\left\langle\frac{\boldsymbol r}{|\boldsymbol r|},\nu\right\rangle^2 .
\]
Consequently, this yields:
\[
|\nabla w|^2
=4w\left(1-\left\langle\frac{\boldsymbol r}{|\boldsymbol r|},\nu\right\rangle^2\right).
\]
Thus $|\nabla w|^2=4w$ exactly where the ambient radial direction has no normal component. At a point where the radial direction is normal to $M$, the tangential gradient vanishes; this quantifies why no positive universal lower bound is available.
Using $\nabla w=2|\boldsymbol r|\nabla|\boldsymbol r|$ from the same lemma, we obtain
\[
|\nabla w|_g^2
=4|\boldsymbol r|^2|\nabla|\boldsymbol r||_g^2
\le4|\boldsymbol r|^2=4w .
\]
Equivalently, the squared norm of the tangential position satisfies $|(\boldsymbol r)^T|^2\le|\boldsymbol r|^2=w$, which yields the same inequality directly.
\end{proof}

\begin{remark}\label{ch06:remark:no_radial_gradient_lower_bound}
The projection inequality yields no uniform positive lower bound for $|\nabla|\boldsymbol r||$ on a general immersion. At a closest point to the ambient origin on a hyperplane not passing through that origin, the tangential position vector vanishes.
\end{remark}

\begin{definition}\label{ch06:definition:radial-weight-control}
On compact subsets of $M\setminus\{\boldsymbol r=0\}$, $w^{-1}$ and $w^{-2}$ are bounded smooth weights. Near $\{\boldsymbol r=0\}$, their integrability must be established separately rather than assumed.
\end{definition}

\begin{theorem}\label{ch06:theorem:distance-two-sided-equivalence}
For an isometric immersion, the following holds:
\[
|\boldsymbol r(x)-\boldsymbol r(x_0)|\le d_g(x_0,x).
\]
If, in addition, there is $a>0$ such that $d_g(x_0,x)\le a|\boldsymbol r(x)-\boldsymbol r(x_0)|$ for all $x$, then
\[
a^{-1}d_g(x_0,x)\le|\boldsymbol r(x)-\boldsymbol r(x_0)|\le d_g(x_0,x).
\]
\end{theorem}
\begin{proof}
Fix $x_0,x\in M$, and let $\gamma:[0,1]\to M$ be any piecewise smooth curve with $\gamma(0)=x_0$ and $\gamma(1)=x$. Differentiating the immersed position along $\gamma$ and using that $\boldsymbol r$ is an isometric immersion give
\begin{equation}\label{ch06:equation:chord_arc_curve_derivative}
\frac{d}{dt}\boldsymbol r(\gamma(t))
=d\boldsymbol r_{\gamma(t)}(\dot\gamma(t)),
\qquad
\left|\frac{d}{dt}\boldsymbol r(\gamma(t))\right|
=|d\boldsymbol r_{\gamma(t)}(\dot\gamma(t))|
=|\dot\gamma(t)|_g .
\end{equation}
The fundamental theorem of calculus and the triangle inequality for the Euclidean integral therefore yield
\begin{equation}\label{ch06:equation:chord_arc_single_curve}
\begin{aligned}
|\boldsymbol r(x)-\boldsymbol r(x_0)|
&=\left|\int_0^1\frac{d}{dt}\boldsymbol r(\gamma(t))\,dt\right|\\
&\le\int_0^1\left|\frac{d}{dt}\boldsymbol r(\gamma(t))\right|dt
=\int_0^1|\dot\gamma(t)|_gdt
=\operatorname{Length}_g(\gamma).
\end{aligned}
\end{equation}
Taking the infimum over all such curves proves
\begin{equation}\label{ch06:equation:chord_arc_intrinsic_upper}
|\boldsymbol r(x)-\boldsymbol r(x_0)|\le d_g(x_0,x).
\end{equation}
Under the additional chord--arc hypothesis $d_g(x_0,x)\le a|\boldsymbol r(x)-\boldsymbol r(x_0)|$, multiplication by $a^{-1}>0$ yields
\begin{equation}\label{ch06:equation:chord_arc_reverse_inequality}
a^{-1}d_g(x_0,x)\le|\boldsymbol r(x)-\boldsymbol r(x_0)|.
\end{equation}
Combining \eqref{ch06:equation:chord_arc_intrinsic_upper} and \eqref{ch06:equation:chord_arc_reverse_inequality} proves the asserted two-sided estimate.
\end{proof}

\begin{remark}\label{ch06:remark:chord_arc_independent_hypothesis}
The reverse estimate in Theorem~\ref{ch06:theorem:distance-two-sided-equivalence} is an explicit chord--arc assumption. It is independent of stability and is not used in the Hardy divergence argument.
\end{remark}

\subsection{Proofs of the Scale-Matched Hardy Inequality and Its Sharpness}\label{ch06:subsection:hardy_proofs_body}

\begin{proposition}\label{ch06:lemma:weighted-hardy-inequality}
Let $M^n$ be a minimal immersed hypersurface without boundary and $n>4$, let $\boldsymbol r:M\to\mathbb R^{n+1}$ be its position immersion, and set $w=|\boldsymbol r|^2$. For every
\[
\varphi\in C_c^\infty(M\setminus\{\boldsymbol r=0\}),
\]
there holds
\begin{equation}\label{ch06:equation:scale_matched_hardy}
\int_Mw^{-1}|\nabla\varphi|^2dV
\ge\frac{(n-4)^2}{4}\int_Mw^{-2}\varphi^2dV .
\end{equation}
\end{proposition}

\begin{proof}
Write $\boldsymbol r^T$ for the tangential component of the ambient position vector. On $M\setminus\{\boldsymbol r=0\}$, one has:
\begin{equation}
\nabla w=2\boldsymbol r^T,
\qquad
|\nabla w|^2=4|\boldsymbol r^T|^2\le4|\boldsymbol r|^2=4w .
\end{equation}
Moreover, if $\{e_i\}$ is a local orthonormal frame on $M$, the differential $d\boldsymbol r$ satisfies
\begin{equation}
\sum_{i=1}^n|d\boldsymbol r(e_i)|^2
=\sum_{i=1}^n|e_i|_g^2=n .
\end{equation}
The tension field of the position immersion is the trace of its second fundamental form. Thus, with $\overline\nabla$ denoting the ambient Euclidean connection, the following holds:
\begin{equation}
\Delta\boldsymbol r
=\sum_{i=1}^n\left(
\overline\nabla_{e_i}d\boldsymbol r(e_i)
-d\boldsymbol r(\nabla_{e_i}e_i)
\right)
=n\overrightarrow H=0
\end{equation}
by minimality. Componentwise, if $\boldsymbol r=(r_1,\ldots,r_{n+1})$, this means $\Delta r_\alpha=0$ for every $\alpha$. Since
\begin{equation}
\sum_{\alpha=1}^{n+1}|\nabla r_\alpha|^2
=\sum_{\alpha=1}^{n+1}\sum_{i=1}^n(e_ir_\alpha)^2
=\sum_{i=1}^n|d\boldsymbol r(e_i)|^2=n,
\end{equation}
we obtain
\begin{equation}
\begin{aligned}
\Delta w
&=\sum_{\alpha=1}^{n+1}\Delta(r_\alpha^2)\\
&=2\sum_{\alpha=1}^{n+1}|\nabla r_\alpha|^2
+2\sum_{\alpha=1}^{n+1}r_\alpha\Delta r_\alpha\\
&=2n+2\langle\boldsymbol r,\Delta\boldsymbol r\rangle
=2n .
\end{aligned}
\end{equation}
Set
\begin{equation}
L=\int_Mw^{-1}|\nabla\varphi|^2dV,
\qquad
R=\int_Mw^{-2}\varphi^2dV .
\end{equation}
Both integrals are finite because $\varphi$ is compactly supported away from $\{w=0\}$. For the same reason, the vector field $X_\varphi=\varphi^2w^{-2}\nabla w$ is smooth and compactly supported in $M\setminus\{w=0\}$. Choose a relatively compact open set $\Omega\Subset M\setminus\{w=0\}$ with smooth boundary such that $\operatorname{supp}X_\varphi\subset\Omega$. The divergence theorem yields
\begin{equation}
\int_M\operatorname{div}X_\varphi\,dV
=\int_\Omega\operatorname{div}X_\varphi\,dV
=\int_{\partial\Omega}\langle X_\varphi,\eta\rangle\,dA=0,
\end{equation}
because $X_\varphi$ vanishes in a neighborhood of $\partial\Omega$. There is also no contribution from infinity since $X_\varphi$ vanishes outside a compact set. This justifies the vanishing of the integrated divergence below. To expand its divergence without suppressing any term, first compute
\begin{equation}
\begin{aligned}
\nabla(\varphi^2w^{-2})
&=w^{-2}\nabla(\varphi^2)+\varphi^2\nabla w^{-2}\\
&=2\varphi w^{-2}\nabla\varphi
-2\varphi^2w^{-3}\nabla w .
\end{aligned}
\end{equation}
Taking the inner product with $\nabla w$ and adding the term containing $\Delta w$ give
\begin{equation}
\begin{aligned}
\operatorname{div}(\varphi^2w^{-2}\nabla w)
={}&\langle\nabla(\varphi^2w^{-2}),\nabla w\rangle
+\varphi^2w^{-2}\Delta w\\
={}&2\varphi w^{-2}\langle\nabla\varphi,\nabla w\rangle
+\varphi^2w^{-2}\Delta w\\
&-2\varphi^2w^{-3}|\nabla w|^2 .
\end{aligned}
\end{equation}
Integrating this identity and using the divergence theorem give
\begin{equation}
0=2nR-2\int_M\varphi^2w^{-3}|\nabla w|^2dV
+2\int_M\varphi w^{-2}\langle\nabla\varphi,\nabla w\rangle dV .
\end{equation}
Since $|\nabla w|^2\le4w$, one has:
\begin{equation}
\int_M\varphi^2w^{-3}|\nabla w|^2dV\le4R .
\end{equation}
It follows that
\begin{equation}
0\ge(2n-8)R
+2\int_M\varphi w^{-2}\langle\nabla\varphi,\nabla w\rangle dV .
\end{equation}
Using $\nabla w^{-1}=-w^{-2}\nabla w$, we rewrite the preceding inequality as
\begin{equation}\label{ch06:equation:hardy_divergence_lower}
2\int_M\varphi\langle\nabla w^{-1},\nabla\varphi\rangle dV
\ge(2n-8)R .
\end{equation}
Equivalently, set
\begin{equation}
G=\int_M\varphi^2w^{-3}|\nabla w|^2dV,
\qquad
J=\int_M\varphi\langle\nabla w^{-1},\nabla\varphi\rangle dV .
\end{equation}
The integrated divergence identity is $0=2nR-2G-2J$, and hence
\begin{equation}
2J=2nR-2G\ge2nR-8R=(2n-8)R .
\end{equation}
This is exactly \eqref{ch06:equation:hardy_divergence_lower}; in particular, the negative sign in $\nabla w^{-1}$ and the direction of $G\le4R$ have been used consistently.
We next estimate the left-hand side from above. For every $\varepsilon>0$, set
\begin{equation}
a=w^{1/2}\varphi\nabla w^{-1},
\qquad
b=w^{-1/2}\nabla\varphi .
\end{equation}
The pointwise Cauchy--Schwarz and Young inequalities yield
\begin{equation}
2\langle a,b\rangle
\le2|a||b|
\le\varepsilon^{-1}|a|^2+\varepsilon|b|^2 .
\end{equation}
The last step can be written as the exact square identity
\begin{equation}
\varepsilon^{-1}|a|^2+\varepsilon|b|^2-2\langle a,b\rangle
=\varepsilon^{-1}|a-\varepsilon b|^2\ge0 .
\end{equation}
Consequently, no sign is lost when the inequality is integrated: the omitted term is explicitly $\varepsilon^{-1}\int|a-\varepsilon b|^2dV\ge0$.
Moreover, we have:
\begin{equation}
|a|^2=w\varphi^2|\nabla w^{-1}|^2,
\qquad
|b|^2=w^{-1}|\nabla\varphi|^2 .
\end{equation}
Integrating these identities over $M$ yields
\begin{equation}
\begin{aligned}
2\int_M\varphi\langle\nabla w^{-1},\nabla\varphi\rangle dV
&=2\int_M
\langle w^{1/2}\varphi\nabla w^{-1},w^{-1/2}\nabla\varphi\rangle dV\\
&\le\varepsilon L
+\varepsilon^{-1}\int_Mw\varphi^2|\nabla w^{-1}|^2dV .
\end{aligned}
\end{equation}
Furthermore, we have:
\begin{equation}
w|\nabla w^{-1}|^2
=w^{-3}|\nabla w|^2
\le4w^{-2},
\end{equation}
and hence
\begin{equation}
2\int_M\varphi\langle\nabla w^{-1},\nabla\varphi\rangle dV
\le\varepsilon L+4\varepsilon^{-1}R .
\end{equation}
Combining this estimate with \eqref{ch06:equation:hardy_divergence_lower} and rearranging yield
\begin{equation}
L\ge\left(\frac{2n-8}{\varepsilon}-\frac4{\varepsilon^2}\right)R .
\end{equation}
It remains to optimize the coefficient. Define
\begin{equation}
\Phi(\varepsilon)=\frac{2(n-4)}{\varepsilon}-\frac4{\varepsilon^2}.
\end{equation}
Then
\begin{equation}
\Phi'(\varepsilon)
=-\frac{2(n-4)}{\varepsilon^2}+\frac8{\varepsilon^3}
=\frac{8-2(n-4)\varepsilon}{\varepsilon^3}.
\end{equation}
Thus $\Phi$ increases for $0<\varepsilon<4/(n-4)$ and decreases for $\varepsilon>4/(n-4)$. Its maximum occurs at $\varepsilon_0=4/(n-4)$, where
\begin{equation}
\Phi(\varepsilon_0)
=\frac{(n-4)^2}{2}-\frac{(n-4)^2}{4}
=\frac{(n-4)^2}{4}.
\end{equation}
The same maximum can be checked without a limiting argument by completing the square:
\begin{equation}
\begin{aligned}
\Phi(\varepsilon)
&=\frac{(n-4)^2}{4}
-\left(\frac{(n-4)^2}{4}
-\frac{2(n-4)}{\varepsilon}+\frac4{\varepsilon^2}\right)\\
&=\frac{(n-4)^2}{4}
-\frac{(n-4)^2\varepsilon^2-8(n-4)\varepsilon+16}{4\varepsilon^2}\\
&=\frac{(n-4)^2}{4}
-\frac{((n-4)\varepsilon-4)^2}{4\varepsilon^2}
\le\frac{(n-4)^2}{4}.
\end{aligned}
\end{equation}
Equality holds exactly at $\varepsilon=\varepsilon_0$.

Substituting $\varepsilon_0$ into the integral estimate proves \eqref{ch06:equation:scale_matched_hardy}. The constant can also be checked by an exact ground-state identity, which displays the two nonnegative error terms. Put
\begin{equation}
\gamma=\frac{n-4}{4}>0,
\qquad
\varphi=w^{-\gamma}\psi .
\end{equation}
Since $\varphi$ is smooth and compactly supported away from $\{w=0\}$, the same is true of $\psi=w^\gamma\varphi$. Differentiation yields
\begin{equation}
\nabla\varphi
=w^{-\gamma}\left(\nabla\psi-\gamma w^{-1}\psi\nabla w\right).
\end{equation}
Define
\begin{equation}
Q_\gamma=\int_Mw^{-2\gamma-1}|\nabla\psi|^2dV,
\qquad
H_\gamma=\int_Mw^{-2\gamma-3}\psi^2|\nabla w|^2dV .
\end{equation}
Because $R=\int_Mw^{-2\gamma-2}\psi^2dV$, expansion of the squared gradient yields
\begin{equation}\label{ch06:equation:hardy_ground_state_expansion}
L=Q_\gamma
-2\gamma\int_Mw^{-2\gamma-2}\psi
\langle\nabla\psi,\nabla w\rangle dV
+\gamma^2H_\gamma .
\end{equation}

Before integrating by parts, the divergence of the weighted radial field is
\begin{equation}
\begin{aligned}
\operatorname{div}(w^{-2\gamma-2}\nabla w)
&=\langle\nabla w^{-2\gamma-2},\nabla w\rangle
+w^{-2\gamma-2}\Delta w\\
&=(-2\gamma-2)w^{-2\gamma-3}|\nabla w|^2
+2nw^{-2\gamma-2}.
\end{aligned}
\end{equation}
Multiplication by $\psi^2$ and integration therefore produce exactly the two terms on the next line.

The middle term can be integrated by parts without a boundary term:
\begin{equation}
\begin{aligned}
&-2\gamma\int_Mw^{-2\gamma-2}\psi
\langle\nabla\psi,\nabla w\rangle dV\\
&\quad=-\gamma\int_Mw^{-2\gamma-2}
\langle\nabla(\psi^2),\nabla w\rangle dV\\
&\quad=\gamma\int_M\psi^2
\operatorname{div}(w^{-2\gamma-2}\nabla w)dV\\
&\quad=2n\gamma R-(2\gamma^2+2\gamma)H_\gamma .
\end{aligned}
\end{equation}
Substitution into \eqref{ch06:equation:hardy_ground_state_expansion} therefore yields the exact identity
\begin{equation}\label{ch06:equation:hardy_ground_state_identity}
L=Q_\gamma+2n\gamma R-(\gamma^2+2\gamma)H_\gamma .
\end{equation}
On the other hand, $|\nabla w|^2\le4w$ implies
\begin{equation}
0\le H_\gamma\le4R .
\end{equation}
Since $\gamma=(n-4)/4$, the following holds:
\begin{equation}
2n\gamma-4\gamma^2-8\gamma
=2\gamma(n-4)-4\gamma^2
=\frac{(n-4)^2}{4}.
\end{equation}
Subtracting this constant times $R$ from \eqref{ch06:equation:hardy_ground_state_identity} yields
\begin{equation}
\begin{aligned}
L-\frac{(n-4)^2}{4}R
&=Q_\gamma+4(\gamma^2+2\gamma)R-(\gamma^2+2\gamma)H_\gamma\\
&=Q_\gamma+(\gamma^2+2\gamma)(4R-H_\gamma)
\ge0 .
\end{aligned}
\end{equation}
Thus the sharp Hardy inequality follows independently from the ground-state expansion, with a transparent gradient defect and radial-projection defect.

The equality mechanisms in the two proofs agree. Equality in the pointwise Young inequality at $\varepsilon_0=1/\gamma$ requires $a=\varepsilon_0b$, namely
\begin{equation}
w\varphi\nabla w^{-1}=\varepsilon_0\nabla\varphi .
\end{equation}
Since $\nabla w^{-1}=-w^{-2}\nabla w$, this is equivalent to
\begin{equation}
\nabla\varphi=-\gamma\varphi w^{-1}\nabla w
=-\gamma\varphi\nabla\log w .
\end{equation}
On the other hand, we have:
\begin{equation}
\nabla(w^\gamma\varphi)
=w^\gamma\nabla\varphi+\gamma w^\gamma\varphi\nabla\log w ,
\end{equation}
Consequently, the Young equality condition is precisely $\nabla\psi=0$ for $\psi=w^\gamma\varphi$. The remaining equality condition is $|\nabla w|^2=4w$, which is exactly $H_\gamma=4R$. Thus the two nonnegative defects in the ground-state identity are not formal inventions: they are respectively the Young defect and the radial-projection defect.

In particular, on a connected noncompact $M$, a compactly supported nonzero $\varphi$ cannot attain equality. The precise domain of this argument is $U:=M\setminus\{w=0\}$, on which $\psi=w^\gamma\varphi$ is defined. Equality yields $Q_\gamma=0$, and hence $\nabla\psi=0$ on $U$; thus $\psi$ is constant on each connected component of $U$. Fix one such component $U_a$ and suppose that its constant is nonzero. Then $U_a$ is contained in the compact set $\operatorname{supp}\psi$; consequently, $U_a$ has compact closure in $U$. Because an open subset of a manifold is locally connected, $U_a$ is open in $U$. Its compactness in $U$, together with local connectedness, makes it both open and closed in $M$: a compact subset of the open set $U$ has a positive distance from $M\setminus U$, and small balls about its points remain in the same component. Connectedness of $M$ would then imply $U_a=M$, contradicting noncompactness of $M$. Therefore the constant must be zero on every component. Since $\varphi=w^{-\gamma}\psi$ on $U$, this yields $\varphi\equiv0$. This argument does not extend $\psi$ across $\{w=0\}$; it uses only compact support and constancy on each component of $U$. It is consistent with the next theorem, where the sharp constant is approached through logarithmic cutoffs rather than attained by one admissible test function.

The support hypothesis is used both to justify the vanishing boundary term and to make every weighted integral finite before the inequalities are rearranged.
\end{proof}

\begin{proposition}\label{ch06:proposition:weighted_hardy_sharpness}
For $M=\mathbb R^n$ with $n>4$, the constant in Proposition~\ref{ch06:lemma:weighted-hardy-inequality} is optimal. More precisely, one has:
\[
\inf_{\substack{\varphi\in C_c^\infty(\mathbb R^n\setminus\{0\})\\\varphi\not\equiv0}}
\frac{\displaystyle\int_{\mathbb R^n}|x|^{-2}|\nabla\varphi|^2dx}
{\displaystyle\int_{\mathbb R^n}|x|^{-4}\varphi^2dx}
=\frac{(n-4)^2}{4}.
\]
\end{proposition}

\begin{proof}
Set
\begin{equation}
\beta=\frac{n-4}{2}>0 .
\end{equation}
An admissible smooth profile can be written explicitly. Set
\begin{equation}
\chi(s)=
\begin{cases}
1, & |s|\le\tfrac12,\\[2pt]
\left[1+\exp\left((1-|s|)^{-1}-(|s|-\tfrac12)^{-1}\right)\right]^{-1},
& \tfrac12<|s|<1,\\[4pt]
0, & |s|\ge1 .
\end{cases}
\end{equation}
On the transition interval $\tfrac12<u<1$, put
\begin{equation}
E(u)=(1-u)^{-1}-(u-\tfrac12)^{-1}.
\end{equation}
As $u\downarrow\tfrac12$, $E(u)\to-\infty$, and $\chi-1$ and all its derivatives tend to zero. As $u\uparrow1$, $E(u)\to+\infty$, and $\chi$ and all its derivatives tend to zero.
More explicitly, with $t=u-1/2>0$ near the left endpoint, one has:
\begin{equation}
E(u)=-t^{-1}+2+O(t),
\qquad
1-\chi(u)=\frac{e^{E(u)}}{1+e^{E(u)}}.
\end{equation}
The exponential factor and every derivative tend to zero as $t\downarrow0$. With $t=1-u>0$ near the right endpoint, the following holds:
\begin{equation}
E(u)=t^{-1}-2+O(t),
\qquad
\chi(u)=\frac{e^{-E(u)}}{1+e^{-E(u)}},
\end{equation}
Consequently, again every derivative is exponentially flat. These asymptotics verify smoothness at the four transition points $\pm1/2$ and $\pm1$, rather than only continuity of the formula. Thus the formula defines a smooth, even function with values in $[0,1]$. It satisfies
\begin{equation}
\chi(s)=1\quad(|s|\le\tfrac12),
\qquad
\chi(s)=0\quad(|s|\ge1),
\end{equation}
and is supported in $[-1,1]$. For $T>1$, introduce the logarithmic variable $t=\log r$ and define
\begin{equation}
\eta_T(t)=\chi\left(\frac tT\right),
\qquad
\varphi_T(x)=r^{-\beta}\eta_T(\log r),
\qquad r=|x|.
\end{equation}
Since $\varphi_T$ is supported in $\{e^{-T}\le r\le e^T\}$, it belongs to $C_c^\infty(\mathbb R^n\setminus\{0\})$. Define
\begin{equation}
L_T=\int_{\mathbb R^n}r^{-2}|\nabla\varphi_T|^2dx,
\qquad
R_T=\int_{\mathbb R^n}r^{-4}\varphi_T^2dx .
\end{equation}
Write $S_{n-1}=\mathcal H^{n-1}(\mathbb S^{n-1})$. Radial integration yields
\begin{equation}
L_T=S_{n-1}\int_0^\infty
 r^{-2}|\partial_r\varphi_T|^2r^{n-1}dr,
\qquad
R_T=S_{n-1}\int_0^\infty
 r^{-4}\varphi_T^2r^{n-1}dr .
\end{equation}
Because $t=\log r$, we have $dt/dr=r^{-1}$ and
\begin{equation}
\partial_r\eta_T(\log r)
=\frac1{rT}\chi'\left(\frac{\log r}{T}\right)
=\frac1r\partial_t\eta_T(t).
\end{equation}
Differentiating $r^{-\beta}\eta_T$ with respect to $r$ therefore yields
\begin{equation}
\begin{aligned}
\partial_r\varphi_T
&=-\beta r^{-\beta-1}\eta_T
+r^{-\beta-1}\partial_t\eta_T\\
&=r^{-\beta-1}(-\beta\eta_T+\partial_t\eta_T),
\end{aligned}
\end{equation}
or, equivalently, one has:
\begin{equation}
r\partial_r\varphi_T
=r^{-\beta}\left(-\beta\eta_T+\partial_t\eta_T\right).
\end{equation}
Moreover, we have:
\begin{equation}
n-2\beta-5
=n-(n-4)-5=-1,
\qquad \frac{dr}{r}=dt .
\end{equation}
The two radial measures can now be transformed separately:
\begin{equation}
\begin{aligned}
r^{-2}|\partial_r\varphi_T|^2r^{n-1}dr
&=r^{n-2\beta-5}
(-\beta\eta_T+\partial_t\eta_T)^2dr\\
&=(-\beta\eta_T+\partial_t\eta_T)^2dt,\\
r^{-4}\varphi_T^2r^{n-1}dr
&=r^{n-2\beta-5}\eta_T^2dr
=\eta_T^2dt .
\end{aligned}
\end{equation}
Consequently, the two integrals become
\begin{equation}
\begin{aligned}
L_T
&=S_{n-1}\int_{-T}^{T}
\left(-\beta\eta_T+\partial_t\eta_T\right)^2dt,\\
R_T
&=S_{n-1}\int_{-T}^{T}\eta_T^2dt .
\end{aligned}
\end{equation}
Expanding the square in $L_T$ yields
\begin{equation}
\begin{aligned}
L_T
={}&\beta^2R_T
-2\beta S_{n-1}\int_{-T}^{T}\eta_T\partial_t\eta_Tdt\\
&+S_{n-1}\int_{-T}^{T}(\partial_t\eta_T)^2dt .
\end{aligned}
\end{equation}
The cross term vanishes exactly, since
\begin{equation}
\int_{-T}^{T}\eta_T\partial_t\eta_Tdt
=\frac12\int_{-T}^{T}\partial_t(\eta_T^2)dt
=\frac12\left[\eta_T^2\right]_{-T}^{T}=0 .
\end{equation}
We therefore obtain the identity
\begin{equation}
L_T=\beta^2R_T
+S_{n-1}\int_{-T}^{T}(\partial_t\eta_T)^2dt .
\end{equation}
It remains to estimate the last two terms. Substituting $s=t/T$ yields
\begin{equation}
R_T=S_{n-1}T\int_{-1}^{1}\chi(s)^2ds .
\end{equation}
We also have:
\begin{equation}
\partial_t\eta_T=\frac1T\chi'\left(\frac tT\right),
\end{equation}
and hence
\begin{equation}
\int_{-T}^{T}(\partial_t\eta_T)^2dt
=\frac1T\int_{-1}^{1}\chi'(s)^2ds .
\end{equation}
Define the fixed positive constants
\begin{equation}
C_0=\int_{-1}^{1}\chi(s)^2ds\ge1,
\qquad
C_1=\int_{-1}^{1}\chi'(s)^2ds<+\infty .
\end{equation}
Here $C_0\ge1$ because $\chi=1$ on an interval of length one. Also $C_1>0$: if $\chi'$ vanished identically, then $\chi$ would be constant, contradicting $\chi(0)=1$ and $\chi(1)=0$.
The preceding identities imply
\begin{equation}
\frac{L_T}{R_T}
=\beta^2+\frac{C_1}{C_0T^2}
=\frac{(n-4)^2}{4}+\frac{C_1}{C_0T^2}.
\end{equation}
The constants also have explicit scale-free bounds. Evenness of $\chi$ and the plateau $\chi=1$ on $[-1/2,1/2]$ imply
\begin{equation}
C_0=1+2\int_{1/2}^{1}\chi(s)^2ds,
\qquad 1\le C_0\le2 .
\end{equation}
Similarly, we have:
\begin{equation}
C_1=2\int_{1/2}^{1}\chi'(s)^2ds,
\end{equation}
Consequently, $C_1$ depends only on the fixed profile and not on $n$ or $T$. Moreover, we have:
\begin{equation}
S_{n-1}T\le R_T\le2S_{n-1}T,
\qquad
S_{n-1}\int_{-T}^{T}(\partial_t\eta_T)^2dt
=\frac{S_{n-1}C_1}{T}.
\end{equation}
The exact ratio formula consequently yields the uniform two-sided estimate
\begin{equation}
0\le \frac{L_T}{R_T}-\frac{(n-4)^2}{4}
=\frac{C_1}{C_0T^2}
\le\frac{C_1}{T^2}.
\end{equation}
This is stronger than merely asserting convergence: the relative defect is $O(T^{-2})$ with a constant fixed before $T$ is chosen.

In particular, we have:
\begin{equation}
\lim_{T\to\infty}\frac{L_T}{R_T}=\frac{(n-4)^2}{4}.
\end{equation}
Proposition~\ref{ch06:lemma:weighted-hardy-inequality} yields $L_T/R_T\ge(n-4)^2/4$ for every admissible test function. Conversely, let $C'>(n-4)^2/4$ and set $\delta=C'-(n-4)^2/4>0$. The exact ratio formula yields
\begin{equation}
\frac{L_T}{R_T}
=\frac{(n-4)^2}{4}+\frac{C_1}{C_0T^2}<C'
\end{equation}
whenever $T>\sqrt{C_1/(C_0\delta)}$. Thus every strictly larger constant fails for a sufficiently large $T$. The lower bound and the optimizing family together prove that the infimum is exactly $(n-4)^2/4$.
\end{proof}

\begin{remark}\label{ch06:remark:weighted_hardy_comparison}
The scale-matched quotient and its exact defect identity are the central contributions of this calculation. The position identities $\Delta w=2n$ and $|\nabla w|^2\le4w$ produce the explicit constant $(n-4)^2/4$ together with two nonnegative error terms that identify the gradient and radial-projection mechanisms. D'Ambrosio--Dipierro's Theorem~2.1 starts with a nonnegative weakly $p$-superharmonic weight and derives a corresponding weighted Hardy inequality \cite[Theorem~2.1]{ch06:DAmbrosioDipierro2014}; our position weight is instead constrained by the minimal-immersion identities above.

The closest hypersurface comparison has a different weight pair. For a minimal hypersurface, Cabr\'e--Miraglio's Theorem~1.4 reduces, for $n\ge3$, to
\[
\frac{(n-2)^2}{4}\int_M\frac{\varphi^2}{|x|^2}dV
+\frac{n^2-4}{4}\int_M
\left(\frac{x}{|x|}\cdot\nu_M\right)^2\frac{\varphi^2}{|x|^2}dV
\le\int_M|\nabla^T\varphi|^2dV
\]
\cite[Theorem~1.4]{ch06:CabreMiraglio2022}. Their gradient integral is unweighted and their critical exponent is based on $n-2$. The present inequality estimates $\int r^{-2}|\nabla\varphi|^2$ against $\int r^{-4}\varphi^2$; consequently, both sides contain one additional inverse-square position weight and the critical parameter becomes $n-4$. Thus neither displayed inequality is obtained by merely renaming the other one. Within this landscape, our formulation yields a general minimal-hypersurface lower bound for the pair $(w^{-1},w^{-2})$, proves its optimality on $\mathbb R^n$ through an explicit logarithmic minimizing sequence with relative defect $O(T^{-2})$, and keeps the singular support condition precise.
\end{remark}

\subsection{Curvature and Weighted Energy}\label{ch06:subsection:curvature_weighted_energy}

With these conventions in place, we turn to the Simons identity and the weighted curvature integrals.

\begin{theorem}\label{ch06:lemma:simons-identity}
For a minimal hypersurface in Euclidean space, with the Laplace--Beltrami convention $\Delta=\operatorname{div}\nabla$, Simons' identity \cite{ch08:Simons1968} reads
\[
\frac12\Delta|A|^2=|\nabla A|^2-|A|^4 .
\]
\end{theorem}

\begin{theorem}\label{ch06:theorem:weighted-second-fundamental-integrability}
Suppose that on a smooth minimal hypersurface $M^n$, $n\ge2$, there are $C,\alpha,\Lambda>0$ such that
\[
|A(x)|^2\le C|\boldsymbol r(x)|^{2\alpha}(1+|\boldsymbol r(x)|)^{-n-2\alpha}
\]
and
\[
\mathcal H^n(M\cap B_s^{n+1}(0))\le\Lambda s^n
\qquad\text{for every }s>0 .
\]
Then, with $|\boldsymbol r|^{-2}|A|^2$ extended by zero on $\{\boldsymbol r=0\}$, one has:
\[
\begin{aligned}
&\int_M|\boldsymbol r|^{-2}|A|^2dV\\
&\quad\le C\Lambda\left(
\frac{2^{n+2}}3+
2^{|2\alpha-2|}
\frac{2^{n+2\alpha-2}}{2^{n+2\alpha-2}-1}
\right)<+\infty .
\end{aligned}
\]
\end{theorem}
\begin{proof}
Write $r=|\boldsymbol r|$ and decompose the punctured position region into the dyadic annuli
\[
D_j=\{x\in M:2^{j-1}\le r(x)<2^j\},\qquad j\in\mathbb Z .
\]
The pointwise decay hypothesis implies $A=0$ on $\{r=0\}$. Throughout this proof, the otherwise singular product $r^{-2}|A|^2$ is extended by zero on that set; this convention is compatible with the limiting values of the dyadic integrals. The pairwise disjoint annuli $D_j$, $j\in\mathbb Z$, cover $\{r>0\}$. By the assumed area bound, the following holds:
\[
\mathcal H^n(D_j)\le\mathcal H^n(M\cap B_{2^j})
\le\Lambda2^{nj}.
\]
For $j\ge1$, we have $r\ge1$ on $D_j$, and hence
\[
|A|^2\le Cr^{2\alpha}(1+r)^{-n-2\alpha}
\le Cr^{-n}.
\]
Consequently, this yields:
\[
\begin{aligned}
\int_{D_j}r^{-2}|A|^2dV
&\le C\int_{D_j}r^{-n-2}dV\\
&\le C2^{-(n+2)(j-1)}\mathcal H^n(D_j)
\le C\Lambda2^{n+2}2^{-2j}.
\end{aligned}
\]
The exponent calculation behind the last line is
\[
-(n+2)(j-1)+nj
=-(n+2)j+(n+2)+nj
=n+2-2j .
\]
Thus no factor of $2^j$ is hidden in the dimensional constant. The estimate is exact for every $j\ge1$, and summation over $j$ is legitimate because $2^{-2j}$ is independent of the geometry of $M$.
Since $\sum_{j=1}^{\infty}2^{-2j}<+\infty$, the contribution from $\{r\ge1\}$ is finite.

For $j\le0$, we have $r<1$ on $D_j$; consequently, $(1+r)^{-n-2\alpha}\le1$ and $|A|^2\le Cr^{2\alpha}$. For every $r\in[2^{j-1},2^j)$, whether $2\alpha-2$ is positive or negative, we have the uniform bound
\[
r^{2\alpha-2}\le2^{|2\alpha-2|}2^{(2\alpha-2)j}.
\]
To verify this estimate, put $p=2\alpha-2$. If $p\ge0$, then $r<2^j$ implies
\[
r^p<2^{pj}\le2^{|p|}2^{pj}.
\]
If $p<0$, the function $r^p$ is decreasing, and $r\ge2^{j-1}$ implies
\[
r^p\le(2^{j-1})^p
=2^{-p}2^{pj}
=2^{|p|}2^{pj}.
\]
Thus the same bound covers both signs of $p$.
It follows that
\[
\begin{aligned}
\int_{D_j}r^{-2}|A|^2dV
&\le C\int_{D_j}r^{2\alpha-2}dV\\
&\le C2^{|2\alpha-2|}2^{(2\alpha-2)j}\mathcal H^n(D_j)
\le C\Lambda2^{|2\alpha-2|}2^{(n+2\alpha-2)j}.
\end{aligned}
\]
Because $n\ge2$ and $\alpha>0$, the exponent $n+2\alpha-2$ is strictly positive. The two series can be evaluated exactly. First, we have:
\[
\sum_{j=1}^{\infty}2^{-2j}
=\frac{2^{-2}}{1-2^{-2}}=\frac13 .
\]
Second, set $q=2^{n+2\alpha-2}>1$. Writing $j=-k$ yields
\[
\sum_{j=-\infty}^{0}q^j
=\sum_{k=0}^{\infty}q^{-k}
=\frac1{1-q^{-1}}
=\frac{q}{q-1}.
\]
The corresponding finite sums are
\[
\sum_{j=1}^{L}2^{-2j}
=\frac{1-2^{-2L}}3\uparrow\frac13,
\qquad
\sum_{j=-K}^{0}q^j
=\frac{1-q^{-(K+1)}}{1-q^{-1}}
\uparrow\frac{q}{q-1}.
\]
These identities justify both the numerical values and the monotonicity in the truncation parameters $K$ and $L$.
Adding the two contributions therefore yields the explicit bound
\[
\begin{aligned}
\int_Mr^{-2}|A|^2dV
&\le C\Lambda2^{n+2}\sum_{j=1}^{\infty}2^{-2j}
+C\Lambda2^{|2\alpha-2|}\sum_{j=-\infty}^{0}q^j\\
&=C\Lambda\left(
\frac{2^{n+2}}3+
2^{|2\alpha-2|}\frac{q}{q-1}
\right)<+\infty .
\end{aligned}
\]
Substitution of $q=2^{n+2\alpha-2}$ proves the estimate in the theorem. The passage from annular bounds to the whole integral uses Tonelli's theorem for nonnegative measurable functions: for every finite $K,L\in\mathbb N$, one has:
\[
\sum_{j=-K}^{L}\int_{D_j}r^{-2}|A|^2dV
=\int_{\bigcup_{j=-K}^{L}D_j}r^{-2}|A|^2dV
\le C\Lambda\left(\frac{2^{n+2}}3+
2^{|2\alpha-2|}\frac{q}{q-1}\right).
\]
As $K,L\to\infty$, the domains increase to $\{r>0\}$. Monotone convergence therefore yields the same bound on $\{r>0\}$, and the zero extension on $\{r=0\}$ adds nothing. Thus the area-growth hypothesis supplies precisely the two estimates used to convert the pointwise decay into global integrability.
\end{proof}

\begin{lemma}\label{ch06:lemma:weighted-liouville-harmonic}
Let $(M^m,g)$ be complete and connected with $m\ge2$ and $\operatorname{Ric}_M\ge0$, and suppose that there are $\nu>0$, $q\ge2$, and $R_0>0$ such that
\[
\operatorname{Vol}B_R(o)\ge\nu R^q
\qquad(R\ge R_0).
\]
If $u\in C^\infty(M)$ is harmonic and
\[
\int_M(1+r^2)^{-1}|\nabla u|^2dV<+\infty,
\]
where $r(x)=d_g(o,x)$, then $u$ is constant.
\end{lemma}
\begin{proof}
For harmonic $u$, Bochner's formula and the Ricci hypothesis yield
\begin{equation}\label{ch06:equation:manifold_harmonic_bochner}
\Delta f\ge0,
\qquad f:=|\nabla u|^2,
\end{equation}
because
\[
\Delta|\nabla u|^2
=2|\nabla^2u|^2+2\operatorname{Ric}(\nabla u,\nabla u)
\ge0 .
\]
Define
\[
T_\rho=\int_{\{r>\rho/2\}}(1+r^2)^{-1}|\nabla u|^2dV .
\]
The assumed finite weighted energy and dominated convergence imply $T_\rho\to0$ as $\rho\to\infty$. Let $x\in M$ be variable and set $\rho=r(x)>0$. If $y\in B_{\rho/2}(x)$, the triangle inequality yields
\begin{equation}\label{ch06:equation:manifold_exterior_ball_inclusion}
r(y)\ge r(x)-d_g(x,y)>\frac\rho2,
\qquad
r(y)\le r(x)+d_g(x,y)<\frac{3\rho}{2}.
\end{equation}
Consequently, this yields:
\[
B_{\rho/2}(x)\subset\{\rho/2<r<3\rho/2\}.
\]
On this ball, $1+r^2<1+9\rho^2/4$, and hence
\begin{equation}\label{ch06:equation:manifold_weight_restoration}
\begin{aligned}
\int_{B_{\rho/2}(x)}|\nabla u|^2dV
&=\int_{B_{\rho/2}(x)}(1+r^2)(1+r^2)^{-1}|\nabla u|^2dV\\
&\le\left(1+\frac{9\rho^2}{4}\right)
\int_{B_{\rho/2}(x)}(1+r^2)^{-1}|\nabla u|^2dV\\
&\le\left(1+\frac{9\rho^2}{4}\right)T_\rho .
\end{aligned}
\end{equation}

The volume lower bound must now be transferred from $o$ to $x$. For every $y\in B_{\rho/2}(o)$, one has:
\[
d_g(x,y)\le d_g(x,o)+d_g(o,y)<\rho+\frac\rho2=\frac{3\rho}{2},
\]
and therefore
\[
B_{\rho/2}(o)\subset B_{3\rho/2}(x).
\]
For $\operatorname{Ric}\ge0$, Bishop--Gromov comparison states that $s^{-m}\operatorname{Vol}B_s(x)$ is nonincreasing in $s$. Applying this at $s=\rho/2$ and $s=3\rho/2$ yields
\[
\frac{\operatorname{Vol}B_{\rho/2}(x)}{(\rho/2)^m}
\ge
\frac{\operatorname{Vol}B_{3\rho/2}(x)}{(3\rho/2)^m}.
\]
Multiplication by $(\rho/2)^m$, followed by $B_{\rho/2}(o)\subset B_{3\rho/2}(x)$ and the assumed volume growth, yields
\begin{equation}\label{ch06:equation:manifold_volume_transfer}
\begin{aligned}
\operatorname{Vol}B_{\rho/2}(x)
&\ge\left(\frac{\rho/2}{3\rho/2}\right)^m
\operatorname{Vol}B_{3\rho/2}(x)\\
&=3^{-m}\operatorname{Vol}B_{3\rho/2}(x)\\
&\ge3^{-m}\operatorname{Vol}B_{\rho/2}(o)
\ge3^{-m}\nu(\rho/2)^q
\end{aligned}
\end{equation}
for $\rho/2\ge R_0$.

Apply Theorem~4.1 of \cite{ch06:BergerDallAraSon2020} to the nonnegative subsolution $f$ with the following parameter choices:
\[
q_{\mathrm{mv}}=1,
\qquad \lambda=0,
\qquad K=0,
\qquad R_{\mathrm{mv}}=\frac\rho2,
\qquad \delta=\frac14 .
\]
The theorem requires $f$ on $B(x,2R_{\mathrm{mv}})=B_\rho(x)$; completeness ensures that this ball does not meet a boundary. Its pointwise conclusion is on
\[
B(x,(1-\delta)R_{\mathrm{mv}})=B_{3\rho/8}(x),
\]
which contains $x$, while its integral is over $B(x,R_{\mathrm{mv}})=B_{\rho/2}(x)$. Since $\lambda R_{\mathrm{mv}}^2=0$ and $R_{\mathrm{mv}}\sqrt{-K}=0$, the constant is independent of $\rho$. Therefore
\[
f(x)
\le\sup_{B_{3\rho/8}(x)}f
\le\frac{C_m}{\operatorname{Vol}B_{\rho/2}(x)}
\int_{B_{\rho/2}(x)}f\,dV .
\]

Here the constant is explicitly
\[
C_{m,\nu,q}=\frac{C_m3^m2^q}{\nu}.
\]
Indeed, we have:
\[
\frac{C_m}{3^{-m}\nu(\rho/2)^q}
=\frac{C_m3^m2^q}{\nu}\rho^{-q},
\]
and the second term in $1+9\rho^2/4$ contributes $\rho^2\rho^{-q}=\rho^{2-q}$. No additional hidden $\rho$-dependence enters the constant.

Inserting \eqref{ch06:equation:manifold_weight_restoration} and \eqref{ch06:equation:manifold_volume_transfer} produces
\begin{equation}\label{ch06:equation:manifold_gradient_infinity_bound}
\begin{aligned}
|\nabla u(x)|^2
&\le\frac{C_m}{3^{-m}\nu(\rho/2)^q}
\left(1+\frac{9\rho^2}{4}\right)T_\rho\\
&=C_{m,\nu,q}\left(\rho^{-q}+\frac94\rho^{2-q}\right)T_\rho\\
&\le \frac{13}4C_{m,\nu,q}\rho^{2-q}T_\rho
\end{aligned}
\end{equation}
for $\rho=r(x)\ge\max\{1,2R_0\}$, where the last inequality uses $\rho^{-q}=\rho^{2-q}\rho^{-2}\le\rho^{2-q}$. Let $E_0=\int_M(1+r^2)^{-1}|\nabla u|^2dV<+\infty$; consequently, $T_\rho\le E_0$ for every $\rho$. In the critical case $q=2$, the estimate becomes
\[
|\nabla u(x)|^2\le\frac{13}4C_{m,\nu,2}T_{r(x)}\longrightarrow0
\quad(r(x)\to\infty).
\]
In the supercritical case $q>2$, one has:
\[
|\nabla u(x)|^2
\le\frac{13}4C_{m,\nu,q}E_0\,r(x)^{2-q}\longrightarrow0 .
\]
These two calculations give
\begin{equation}\label{ch06:equation:manifold_gradient_vanishes_infinity}
\lim_{r(x)\to\infty}|\nabla u(x)|^2=0 .
\end{equation}

Finally, fix $z\in M$. For every $S>r(z)$, the maximum principle for the subharmonic function $f=|\nabla u|^2$ on the compact ball $\overline B_S(o)$ yields
\[
f(z)\le\sup_{\overline B_S(o)}f
=\max_{\partial B_S(o)}f .
\]
The second equality follows because an interior maximum of a subharmonic function forces local constancy, in which case the same value also occurs on the boundary; otherwise the maximum lies on the boundary. Given $\varepsilon>0$, equation~\eqref{ch06:equation:manifold_gradient_vanishes_infinity} implies that $\max_{\partial B_S(o)}f\le\varepsilon$ for every sufficiently large $S$. Therefore $f(z)\le\varepsilon$ for every $\varepsilon>0$, and hence $\nabla u(z)=0$. Since $z$ is arbitrary and $M$ is connected, $u$ is constant.
\end{proof}

\begin{remark}\label{ch06:remark:weighted_liouville_geometric_scope}
The Ricci, volume-growth, and weighted-energy hypotheses belong to the abstract manifold $(M,g)$. They are not deduced from stability of a Euclidean minimal immersion.
\end{remark}

\begin{proposition}\label{ch06:lemma:harmonic-gradient-weighted-integrability}
Let $(M^m,g)$ satisfy all hypotheses of Lemma~\ref{ch06:lemma:weighted-liouville-harmonic}, and suppose in addition that there is $\Lambda>0$ such that
\[
\operatorname{Vol}B_s(o)\le\Lambda s^m
\qquad(s>0).
\]
Assume that $u\in C^\infty(M)$ is harmonic and that there are $C,\alpha>0$ for which
\[
|\nabla u(x)|^2
\le C r(x)^{2\alpha}(1+r(x))^{-m-2\alpha}
\qquad(x\in M).
\]
Then
\[
\begin{aligned}
&\int_M(1+r^2)^{-1}|\nabla u|^2dV\\
&\quad\le C\Lambda\left(
\frac{2^{m+2}}3+
\frac{2^{m+2\alpha}}{2^{m+2\alpha}-1}
\right)<+\infty ,
\end{aligned}
\]
and $u$ is constant.
\end{proposition}
\begin{proof}
For $j\in\mathbb Z$, define the dyadic region
\[
D_j=\{x\in M:2^{j-1}\le r(x)<2^j\}.
\]
These regions are pairwise disjoint and cover $M\setminus\{o\}$, while $\{o\}$ has $m$-dimensional volume zero. The upper volume-growth hypothesis yields
\begin{equation}\label{ch06:equation:harmonic_dyadic_volume}
\operatorname{Vol}(D_j)
\le\operatorname{Vol}B_{2^j}(o)
\le\Lambda2^{mj}.
\end{equation}
On $D_j$ with $j\le0$, we have $r<1$. Thus $(1+r^2)^{-1}\le1$ and $(1+r)^{-m-2\alpha}\le1$. Since $2\alpha>0$ and $r<2^j$, the following holds:
\[
(1+r^2)^{-1}|\nabla u|^2
\le C r^{2\alpha}
\le C2^{2\alpha j}.
\]
Combining this pointwise estimate with \eqref{ch06:equation:harmonic_dyadic_volume} yields
\begin{equation}\label{ch06:equation:harmonic_near_dyadic}
\int_{D_j}(1+r^2)^{-1}|\nabla u|^2dV
\le C\Lambda2^{(m+2\alpha)j}
\qquad(j\le0).
\end{equation}
Set $q_0=2^{m+2\alpha}>1$.
The strict inequality $q_0>1$ follows from $m\ge2$ and $\alpha>0$, since $m+2\alpha>0$. In the near-region exponent, no cancellation occurs:
\[
2\alpha j+mj=(m+2\alpha)j .
\]
This explains why the same volume bound can be used on every negative dyadic level while retaining a summable geometric series. Writing $j=-k$ and summing the geometric series give
\begin{equation}\label{ch06:equation:harmonic_near_series}
\sum_{j=-\infty}^{0}q_0^j
=\sum_{k=0}^{\infty}q_0^{-k}
=\frac1{1-q_0^{-1}}
=\frac{q_0}{q_0-1}.
\end{equation}
Equations~\eqref{ch06:equation:harmonic_near_dyadic} and \eqref{ch06:equation:harmonic_near_series} therefore yield
\[
\int_{\{r<1\}}(1+r^2)^{-1}|\nabla u|^2dV
\le C\Lambda\frac{2^{m+2\alpha}}{2^{m+2\alpha}-1}.
\]

For $j\ge1$, we have $r\ge2^{j-1}\ge1$. The inequalities $1+r\ge r$ and $1+r^2\ge r^2$ imply the pointwise bound
\begin{equation}\label{ch06:equation:harmonic_far_pointwise}
\begin{aligned}
(1+r^2)^{-1}|\nabla u|^2
&\le C r^{-2}r^{2\alpha}(1+r)^{-m-2\alpha}\\
&\le C r^{-m-2}
\le C2^{-(m+2)(j-1)}.
\end{aligned}
\end{equation}
At the far endpoint, the pointwise powers and the volume power combine according to
\begin{equation}\label{ch06:equation:harmonic_far_exponent}
-(m+2)(j-1)+mj=m+2-2j .
\end{equation}
The extra factor $r^{-2}$ in $(1+r^2)^{-1}$ is therefore exactly what changes the borderline $r^{-m}$ decay into a summable $2^{-2j}$ annular bound. Without this factor, each annulus would only have a uniform $O(1)$ estimate, and the series argument would not converge.
Using \eqref{ch06:equation:harmonic_dyadic_volume} again, we obtain
\[
\begin{aligned}
\int_{D_j}(1+r^2)^{-1}|\nabla u|^2dV
&\le C2^{-(m+2)(j-1)}\operatorname{Vol}(D_j)\\
&\le C\Lambda2^{m+2}2^{-2j}.
\end{aligned}
\]
Summing over $j\ge1$ and evaluating
\[
\sum_{j=1}^{\infty}2^{-2j}
=\frac{2^{-2}}{1-2^{-2}}=\frac13
\]
give
\[
\int_{\{r\ge1\}}(1+r^2)^{-1}|\nabla u|^2dV
\le C\Lambda\frac{2^{m+2}}3 .
\]
Adding the near- and far-region estimates proves the displayed explicit bound. More formally, for every finite $K,L\in\mathbb N$, summing the annular estimates over $-K\le j\le L$ yields the same uniform bound on $\bigcup_{j=-K}^{L}D_j$. The integrand is nonnegative, and these domains increase to $M\setminus\{o\}$ as $K,L\to\infty$. Tonelli's theorem permits the finite sum to be written as an integral over the union, and monotone convergence then yields
\[
\begin{aligned}
&\int_M(1+r^2)^{-1}|\nabla u|^2dV\\
&\quad=\lim_{K,L\to\infty}
\int_{\bigcup_{j=-K}^{L}D_j}(1+r^2)^{-1}|\nabla u|^2dV\\
&\quad\le C\Lambda\left(
\frac{2^{m+2}}3+
\frac{2^{m+2\alpha}}{2^{m+2\alpha}-1}
\right)<+\infty .
\end{aligned}
\]
In particular, the weighted energy required by Lemma~\ref{ch06:lemma:weighted-liouville-harmonic} is finite; that lemma therefore implies that $u$ is constant.
\end{proof}

\subsection{Proofs of the Euclidean Weighted Liouville Criteria}\label{ch06:subsection:euclidean_liouville_proofs_body}

\begin{proof}[Proof of Theorem~\ref{ch06:lemma:weighted-liouville-intro}]
Define
\begin{equation}
T_R=\int_{|y|>R/2}|y|^{-2}|\nabla u(y)|^2dy .
\end{equation}
To verify the tail limit without assuming any additional decay, put $g(y)=|y|^{-2}|\nabla u(y)|^2$ and truncate it outside $|y|>R/2$. The integrability and domination hypotheses used in dominated convergence are
\begin{equation}\label{ch06:equation:flat_tail_domination}
g\in L^1(\mathbb R^n),\qquad
g_R=\mathbf1_{\{|y|>R/2\}}g,\qquad
|g_R|\le g,\qquad
T_R=\int_{\mathbb R^n}g_R\,dy .
\end{equation}
For almost every fixed $y$, the value $g(y)$ is finite and $\mathbf1_{\{|y|>R/2\}}(y)=0$ once $R\ge2|y|$; hence $g_R(y)\to0$. Dominated convergence therefore yields $T_R\to0$ as $R\to\infty$. We next prove that $|\nabla u(x)|$ tends to zero as $|x|\to\infty$. Let $x\in\mathbb R^n$ be arbitrary and set $R=|x|>0$. For every $y\in B_{R/2}(x)$, the two forms of the triangle inequality yield
\begin{equation}\label{ch06:equation:flat_exterior_ball_inclusion}
|y|\ge |x|-|y-x|>\frac R2,
\qquad
|y|\le |x|+|y-x|<\frac{3R}{2}.
\end{equation}
Thus $B_{R/2}(x)\subset\{R/2<|y|<3R/2\}$, and weight restoration yields
\begin{equation}\label{ch06:equation:flat_weight_restoration}
\begin{aligned}
\int_{B_{R/2}(x)}|\nabla u|^2dy
&=\int_{B_{R/2}(x)}|y|^2\,|y|^{-2}|\nabla u|^2dy\\
&\le\frac{9R^2}{4}
\int_{B_{R/2}(x)}|y|^{-2}|\nabla u|^2dy\\
&\le\frac{9R^2}{4}T_R .
\end{aligned}
\end{equation}
All factors in this estimate are finite: the ball stays in $|y|>R/2$; consequently, the restored weight has no singularity, and $T_R\le E<+\infty$. The factor $9R^2/4$ is simply the square of the strict upper bound $|y|<3R/2$; using a non-strict inequality in the final estimate is therefore valid.

Every partial derivative $\partial_iu$ is harmonic because differentiation commutes on $\mathbb R^n$:
\begin{equation}
\Delta(\partial_iu)=\partial_i(\Delta u)=0 .
\end{equation}
The solid-ball mean value property for the harmonic function $\partial_iu$ yields the exact identity
\begin{equation}\label{ch06:equation:flat_partial_mean_value}
\partial_iu(x)
=\frac1{|B_{R/2}(x)|}\int_{B_{R/2}(x)}\partial_iu(y)\,dy .
\end{equation}
The volume of $B_{R/2}(x)$ is
\begin{equation}
|B_{R/2}(x)|=\omega_n(R/2)^n
=\frac{\omega_nR^n}{2^n}.
\end{equation}
For the probability measure $|B_{R/2}(x)|^{-1}dy$, Jensen's inequality states
\begin{equation}
\left||B_{R/2}(x)|^{-1}\int_{B_{R/2}(x)}v\,dy\right|^2
\le |B_{R/2}(x)|^{-1}\int_{B_{R/2}(x)}|v|^2dy .
\end{equation}
Applying this with $v=\partial_iu$ therefore yields
\begin{equation}
\begin{aligned}
|\partial_iu(x)|^2
&=\left|\frac{2^n}{\omega_nR^n}
\int_{B_{R/2}(x)}\partial_iu(y)dy\right|^2\\
&\le\frac{2^n}{\omega_nR^n}
\int_{B_{R/2}(x)}|\partial_iu(y)|^2dy .
\end{aligned}
\end{equation}
Summing over $i=1,\dots,n$ and inserting \eqref{ch06:equation:flat_weight_restoration} give
\begin{equation}\label{ch06:equation:flat_gradient_infinity_bound}
|\nabla u(x)|^2
\le\frac{2^n}{\omega_nR^n}
\int_{B_{R/2}(x)}|\nabla u|^2dy
\le\frac{9\,2^{n-2}}{\omega_n}R^{2-n}T_R .
\end{equation}
If $n>2$, then $R^{2-n}\to0$ and $T_R$ is bounded by $E$. If $n=2$, then $R^{2-n}=1$ and $T_R\to0$. Hence the right-hand side tends to zero as $R=|x|\to\infty$, proving
\begin{equation}\label{ch06:equation:flat_gradient_vanishes_infinity}
\lim_{|x|\to\infty}|\nabla u(x)|=0 .
\end{equation}

Now fix $z\in\mathbb R^n$ and an index $i$, and write $v=\partial_iu$. Both $v$ and $-v$ are harmonic. The maximum principle for each of them yields
\begin{equation}
\sup_{\overline B_S(0)}v=\max_{\partial B_S(0)}v,
\qquad
\sup_{\overline B_S(0)}(-v)=\max_{\partial B_S(0)}(-v),
\end{equation}
and consequently
\begin{equation}
\sup_{\overline B_S(0)}|v|=\max_{\partial B_S(0)}|v| .
\end{equation}
For every $S>|z|$, this yields
\begin{equation}
|v(z)|\le\max_{\partial B_S(0)}|v|
\le\max_{\partial B_S(0)}|\nabla u| .
\end{equation}
Given $\varepsilon>0$, equation~\eqref{ch06:equation:flat_gradient_vanishes_infinity} supplies $S_\varepsilon>|z|$ such that the boundary maximum is at most $\varepsilon$ for every $S\ge S_\varepsilon$. Combining this choice with the preceding estimate yields
\begin{equation}\label{ch06:equation:flat_partial_epsilon_bound}
\forall\varepsilon>0\ \exists S_\varepsilon>|z|:\qquad
S\ge S_\varepsilon
\quad\Longrightarrow\quad
|v(z)|\le\max_{\partial B_S(0)}|\nabla u|\le\varepsilon .
\end{equation}
Since the left-hand side is independent of $S$ and $\varepsilon$, it follows that
\begin{equation}\label{ch06:equation:flat_partial_vanishes}
0\le|v(z)|\le\inf_{\varepsilon>0}\varepsilon=0,
\qquad\text{hence}\qquad v(z)=\partial_iu(z)=0 .
\end{equation}
Since $z$ and $i$ are arbitrary, $\nabla u\equiv0$ on $\mathbb R^n$, and connectedness proves that $u$ is constant.
\end{proof}

\begin{proposition}\label{ch06:lemma:harmonic-gradient-integrable-intro}
Suppose $u$ is harmonic on $\mathbb R^n$, $n\ge2$, and there are $C,\alpha>0$ such that
\[
|\nabla u(y)|^2\le C|y|^{2\alpha}(1+|y|)^{-n-2\alpha}
\]
for all $y$. Then $\int_{\mathbb R^n}|y|^{-2}|\nabla u|^2dy<+\infty$, and $u$ is constant.
\end{proposition}

\begin{proof}
Set $S_{n-1}=\mathcal H^{n-1}(\mathbb S^{n-1})$. On $B_1$, we have $(1+r)^{-n-2\alpha}\le1$, and hence
\begin{equation}
\begin{aligned}
\int_{B_1}|y|^{-2}|\nabla u(y)|^2dy
&\le C\int_{B_1}|y|^{2\alpha-2}dy\\
&=CS_{n-1}\int_0^1r^{n+2\alpha-3}dr\\
&=\frac{CS_{n-1}}{n+2\alpha-2}.
\end{aligned}
\end{equation}
The radial exponent is $n+2\alpha-3$, and the integral at the origin is finite precisely when
\begin{equation}
n+2\alpha-3>-1
\quad\Longleftrightarrow\quad
n+2\alpha-2>0 .
\end{equation}
The denominator is strictly positive because $n\ge2$ and $\alpha>0$. On the exterior region, $1+r\ge r$ implies
\begin{equation}
r^{2\alpha-2}(1+r)^{-n-2\alpha}
\le r^{2\alpha-2}r^{-n-2\alpha}
=r^{-n-2}.
\end{equation}
Consequently, the weighted integrand itself satisfies
\begin{equation}
|y|^{-2}|\nabla u(y)|^2
\le C|y|^{2\alpha-2}(1+|y|)^{-n-2\alpha}
\le C|y|^{-n-2}.
\end{equation}
Polar coordinates transform the remaining radial power according to
\begin{equation}
|y|^{-n-2}dy
=r^{-n-2}r^{n-1}dr\,d\sigma
=r^{-3}dr\,d\sigma .
\end{equation}
Thus
\begin{equation}
\begin{aligned}
\int_{\mathbb R^n\setminus B_1}|y|^{-2}|\nabla u(y)|^2dy
&\le CS_{n-1}\int_1^\infty r^{-n-2}r^{n-1}dr\\
&=CS_{n-1}\int_1^\infty r^{-3}dr
=\frac{CS_{n-1}}2 .
\end{aligned}
\end{equation}
Adding the two estimates yields
\begin{equation}
\int_{\mathbb R^n}|y|^{-2}|\nabla u|^2dy
\le CS_{n-1}\left(\frac1{n+2\alpha-2}+\frac12\right)<+\infty .
\end{equation}
Theorem~\ref{ch06:lemma:weighted-liouville-intro} therefore applies and shows that $u$ is constant.
\end{proof}

\begin{theorem}\label{ch06:theorem:bernstein-rigidity-stable-minimal}
For every smooth, connected, complete, two-sided stable minimal immersion $F:(M^n,g)\to\mathbb R^{n+1}$ with $2\le n\le6$, $A\equiv0$ and $F(M)$ is an affine $n$-plane \cite[Corollary~1.2]{ch05:HongLiWang2026}.
\end{theorem}

\begin{lemma}\label{ch06:lemma:tangent-cone-stability-dichotomy}
Let $V$ be a stationary integral $n$-varifold in a neighborhood of $0$, with $0\in\operatorname{spt}\|V\|$. If some tangent cone of $V$ at $0$ is a multiplicity-one flat hyperplane, then $0$ is a regular point. If $0$ is singular, no tangent cone at $0$ has this form \cite{ch08:Allard1972}.
\end{lemma}

\begin{theorem}\label{ch06:theorem:weighted-integral-singularity-removability}
Let $V$ be a stationary integral $n$-varifold in a punctured neighborhood of $0$ with no other singular point. Assume in addition that $V$ extends to a stationary integral $n$-varifold in a full neighborhood of $0$, with $0\in\operatorname{spt}\|V\|$. If some tangent cone at $0$ is a multiplicity-one flat hyperplane, then the extended varifold is regular at $0$ and agrees near $0$ with a smooth embedded minimal hypersurface \cite{ch08:Allard1972}.
\end{theorem}
\begin{remark}\label{ch06:remark:singularity_removability_regularity_input}
Lemma~\ref{ch06:lemma:tangent-cone-stability-dichotomy} supplies the regularity alternative used in Theorem~\ref{ch06:theorem:weighted-integral-singularity-removability}: the multiplicity-one flat tangent cone places the extended varifold in the regular alternative, and its local support is consequently a smooth embedded minimal hypersurface.
\end{remark}

\begin{corollary}\label{ch06:corollary:divergent-integral-nonremovable-singularity}
For a smooth minimal cone $C(\Sigma)$ of dimension $n\ge2$ with compact smooth link $\Sigma$, and for every $R>1$, one has:
\[
\int_{C(\Sigma)\cap(B_R\setminus B_1)}r^{2-n}|A|^2dV
=\left(\int_\Sigma|A_\Sigma|^2d\sigma\right)\log R .
\]
If the link is nonflat, this critical energy diverges logarithmically.
\end{corollary}
\begin{proof}
On $C(\Sigma)\setminus\{0\}$, use the polar representation $y=s\sigma$, where $s=|y|$ and $\sigma\in\Sigma$. The cone parametrization has radial tangent $\partial_s$ and link tangents scaled by $s$, while its unit normal is independent of $s$. If $X$ is a fixed tangent vector to $\Sigma$, the shape operators therefore satisfy
\[
\mathcal S_C(s\sigma)(X)=\mathcal S_\Sigma(\sigma)(X),
\qquad
\mathcal S_C(s\sigma)(s^{-1}X)
=s^{-1}\mathcal S_\Sigma(\sigma)(X).
\]
Since $s^{-1}X$ has the same normalization relative to the cone metric as $X$ has relative to the link metric, taking the tensor norm yields
\[
A_C(s\sigma)=s^{-1}A_\Sigma(\sigma),
\qquad
|A_C(s\sigma)|^2=s^{-2}|A_\Sigma(\sigma)|^2 .
\]
The induced volume element is
\[
dV_C=s^{n-1}ds\,d\sigma .
\]
Consequently, the weighted integrand satisfies
\[
s^{2-n}|A_C(s\sigma)|^2dV_C
=s^{2-n}s^{-2}|A_\Sigma(\sigma)|^2s^{n-1}ds\,d\sigma
=|A_\Sigma(\sigma)|^2\frac{ds}{s}\,d\sigma .
\]

The use of Fubini's theorem is justified by nonnegativity and by finiteness for each fixed $R>1$: compactness of $\Sigma$ yields finite $c_\Sigma$, and $\int_1^Rds/s=\log R$ is finite. Thus the angular and radial integrations may be performed in either order without truncating the integrand.

Fubini's theorem therefore yields
\[
\begin{aligned}
\int_{C(\Sigma)\cap(B_R\setminus B_1)}r^{2-n}|A|^2dV
&=\int_1^R\int_\Sigma
|A_\Sigma(\sigma)|^2\frac{ds}{s}\,d\sigma\\
&=\left(\int_\Sigma|A_\Sigma|^2d\sigma\right)
\int_1^R\frac{ds}{s}\\
&=c_\Sigma\log R .
\end{aligned}
\]
If the link is nonflat, choose $\sigma_0\in\Sigma$ with $|A_\Sigma(\sigma_0)|>0$. By continuity, there are a neighborhood $U\subset\Sigma$ and $\delta>0$ such that $|A_\Sigma|^2\ge\delta$ on $U$. Hence
\[
c_\Sigma\ge\delta\,\mathcal H^{n-1}(U)>0,
\]
and $c_\Sigma\log R\to+\infty$ as $R\to\infty$.
\end{proof}

\begin{corollary}\label{ch06:corollary:position-map-affine-decomposition}
Under the hypotheses of Theorem~\ref{ch06:theorem:bernstein-rigidity-stable-minimal}, there are a vector $a\in\mathbb R^{n+1}$, an orthonormal family $\{v_1,\ldots,v_n\}\subset\mathbb R^{n+1}$, and a diffeomorphism $Y=(y_1,\ldots,y_n):M\to\mathbb R^n$ such that
\[
F(x)=a+\sum_{\alpha=1}^n y_\alpha(x)v_\alpha
\qquad(x\in M).
\]
Equivalently, $F\circ Y^{-1}(y)=a+\sum_{\alpha=1}^ny_\alpha v_\alpha$ for every $y\in\mathbb R^n$.
\end{corollary}
\begin{proof}
Theorem~\ref{ch06:theorem:bernstein-rigidity-stable-minimal} provides $a\in\mathbb R^{n+1}$ and an $n$-dimensional linear subspace $P_0$ such that $F(M)=a+P_0$. Choose an orthonormal basis $v_1,\ldots,v_n$ of $P_0$ and define
\[
y_\alpha(x)=\langle F(x)-a,v_\alpha\rangle,
\qquad
Y(x)=(y_1(x),\ldots,y_n(x)).
\]
Because $F(x)-a\in P_0$, expansion in the orthonormal basis yields
\[
F(x)-a=\sum_{\alpha=1}^n\langle F(x)-a,v_\alpha\rangle v_\alpha
=\sum_{\alpha=1}^ny_\alpha(x)v_\alpha .
\]
For every $X\in T_xM$, differentiation yields
\[
dY_x(X)=(\langle dF_x(X),v_1\rangle,\ldots,\langle dF_x(X),v_n\rangle).
\]
Since $F$ is an isometric immersion with values in $a+P_0$, the vector $dF_x(X)$ lies in $P_0$ and satisfies
\[
|dY_x(X)|^2
=\sum_{\alpha=1}^n\langle dF_x(X),v_\alpha\rangle^2
=|dF_x(X)|^2
=|X|_g^2 .
\]
Thus $Y$ is a local isometry. More explicitly, if $\{e_1,\ldots,e_n\}$ is an orthonormal basis of $T_xM$, the preceding identity yields
\[
\langle dY_x(e_i),dY_x(e_j)\rangle
=\langle e_i,e_j\rangle_g=\delta_{ij}.
\]
Hence $dY_x$ sends an orthonormal basis to an orthonormal basis and has determinant $\pm1$ in these bases. In particular, it is invertible. Completeness of $(M,g)$ implies that the local isometry $Y:M\to\mathbb R^n$ is a covering map. The target $\mathbb R^n$ is simply connected and $M$ is connected; consequently, this covering is one-sheeted; therefore $Y$ is a global diffeomorphism.
In detail, a covering of a simply connected target is trivial over the target. Its connected components are copies of the target, and connectedness of the source $M$ leaves only one component. Thus every fiber has exactly one point, which proves global injectivity; covering surjectivity was already part of the covering property. Smoothness of the inverse follows from the inverse function theorem because $dY$ is invertible everywhere. Substituting $x=Y^{-1}(y)$ into the expansion proves the equivalent affine formula.
\end{proof}

\section{Properness and Calabi Projections}\label{ch06:section:properness_calabi}

In this section, we complement the preceding weighted estimates with geometric consequences of the cited stable-flatness theorem. The arguments distinguish the image of an immersion from its parametrization; this distinction is essential when properness is deduced from flatness of the image.

\begin{definition}\label{ch06:def:proper-immersion}
An immersion $F:M\to\mathbb R^{n+1}$ is proper if $F^{-1}(K)$ is compact for every compact set $K\subset\mathbb R^{n+1}$.
\end{definition}

\begin{remark}\label{ch06:remark:proper-sequence-criterion}
If $(M,g)$ is complete, properness is equivalent to the implication
\[
d_g(x_0,x_j)\longrightarrow+\infty
\quad\Longrightarrow\quad
|F(x_j)|\longrightarrow+\infty .
\]
Indeed, an escaping sequence whose ambient images remain bounded lies in the noncompact preimage of a closed ambient ball. Conversely, a noncompact closed preimage of a compact set contains a sequence escaping every intrinsic closed ball; those balls are compact by Hopf--Rinow.
\end{remark}

\begin{definition}\label{ch06:definition:calabi-projection-corrected}
For a linear subspace $V\subset\mathbb R^{n+1}$ of dimension $n-1$, denote by $P_V:\mathbb R^{n+1}\to V$ the orthogonal projection. The codimension-two projection problem asks whether $P_V(F(M))$ is unbounded for a complete nonflat minimal immersion $F:M^n\to\mathbb R^{n+1}$ \cite{ch05:ColdingMinicozzi2008CY}.
\end{definition}

\begin{corollary}\label{ch06:corr:stable-proper}
Let $F:(M^n,g)\to\mathbb R^{n+1}$ be a smooth, connected, complete, two-sided stable minimal immersion with $2\le n\le6$. Then $F$ is a diffeomorphism onto an affine $n$-plane and is proper. Moreover, for every $x_0,x_1\in M$, one has:
\[
|F(x_1)-F(x_0)|=d_g(x_0,x_1).
\]
\end{corollary}
\begin{proof}
Our starting point is the affine-plane conclusion of Theorem~\ref{ch06:theorem:bernstein-rigidity-stable-minimal}, which yields a point $a\in\mathbb R^{n+1}$ and an $n$-dimensional linear subspace $P_0$ such that
\[
F(M)=a+P_0.
\]
Choose an orthonormal basis $v_1,\ldots,v_n$ of $P_0$. Since $F$ is an immersion of dimension $n$ and its image is contained in $a+P_0$, the differential $dF_x$ maps $T_xM$ isomorphically onto $P_0$. Consequently, for every $x\in M$ there are uniquely determined real coordinates $y_1(x),\ldots,y_n(x)$ such that
\begin{equation}\label{ch06:equation:flat_position_coordinates}
F(x)=a+\sum_{\alpha=1}^n y_\alpha(x)v_\alpha .
\end{equation}
The coordinate map $Y=(y_1,\ldots,y_n):M\to\mathbb R^n$ is smooth. For every $X\in T_xM$, differentiating \eqref{ch06:equation:flat_position_coordinates} yields
\[
dF_x(X)=\sum_{\alpha=1}^n(Xy_\alpha)v_\alpha,
\qquad
dY_x(X)=(Xy_1,\ldots,Xy_n).
\]
Orthonormality of $\{v_\alpha\}$ and the isometric-immersion property therefore imply
\begin{equation}\label{ch06:equation:coordinate_local_isometry}
|dY_x(X)|^2
=\sum_{\alpha=1}^n(Xy_\alpha)^2
=|dF_x(X)|^2
=|X|_g^2 .
\end{equation}
Thus $Y$ is a local isometry from the complete connected manifold $(M,g)$ to $\mathbb R^n$. A local isometry with complete source is a covering map; since $\mathbb R^n$ is simply connected and $M$ is connected, this covering is a diffeomorphism. Equation~\eqref{ch06:equation:flat_position_coordinates} then shows that $F$ itself is a diffeomorphism onto $a+P_0$.

To calculate the induced distance, let $x_0,x_1\in M$ and put $y_0=Y(x_0)$, $y_1=Y(x_1)$. Define the straight segment and its lift by
\[
y(t)=(1-t)y_0+ty_1,
\qquad
\gamma_0(t)=Y^{-1}(y(t)),
\qquad0\le t\le1 .
\]
Equation~\eqref{ch06:equation:coordinate_local_isometry} and the formula for $dY$ imply that $Y^{-1}$ preserves lengths as well. Hence
\[
|\dot\gamma_0(t)|_g=|\dot y(t)|=|y_1-y_0|,
\]
and therefore
\[
\begin{aligned}
d_g(x_0,x_1)
&\le\int_0^1|\dot\gamma_0(t)|_gdt\\
&=\int_0^1|y_1-y_0|dt
=|y_1-y_0|
=|F(x_1)-F(x_0)|.
\end{aligned}
\]
For the reverse inequality, take any piecewise smooth curve $\gamma:[0,1]\to M$ joining $x_0$ to $x_1$. Equation~\eqref{ch06:equation:coordinate_local_isometry} yields
\[
|F(x_1)-F(x_0)|
\le\int_0^1\left|\frac d{dt}F(\gamma(t))\right|dt
=\int_0^1|\dot\gamma(t)|_gdt .
\]
Taking the infimum over all such curves yields $|F(x_1)-F(x_0)|\le d_g(x_0,x_1)$. The two inequalities prove the displayed distance identity.

For this purpose, we verify properness. Let $K\subset\mathbb R^{n+1}$ be compact and denote by $Q:\mathbb R^{n+1}\to P_0$ the orthogonal projection. The set $Q(K-a)$ is compact in $P_0$. In the coordinates determined by $\{v_\alpha\}$, define
\[
\mathcal K=\{(z_1,\ldots,z_n):\sum_{\alpha=1}^nz_\alpha v_\alpha\in Q(K-a)\}.
\]
The map
\[
\Phi(z)=\sum_{\alpha=1}^nz_\alpha v_\alpha,
\qquad
|\Phi(z)|=|z|,
\]
is a linear isometry from $\mathbb R^n$ onto $P_0$, and $\mathcal K=\Phi^{-1}(Q(K-a))$. Since $Q$ and translation are continuous, $Q(K-a)$ is compact; since $\Phi$ is a homeomorphism, $\mathcal K$ is compact in $\mathbb R^n$. Equation~\eqref{ch06:equation:flat_position_coordinates} implies
\[
F^{-1}(K)=Y^{-1}(\mathcal K).
\]
Because $Y$ is a diffeomorphism, $Y^{-1}(\mathcal K)$ is compact. Therefore $F$ is proper.
\end{proof}

\begin{theorem}\label{ch06:thm:half-space-stable}
Let $F:(M^n,g)\to\mathbb R^{n+1}$ be a smooth, connected, complete, two-sided stable minimal immersion with $2\le n\le6$. If
\[
F(M)\subset H=\{y\in\mathbb R^{n+1}:\langle y-a_0,\mathsf n\rangle\ge0\}
\]
for some $a_0\in\mathbb R^{n+1}$ and a unit vector $\mathsf n$, then $F(M)$ is an affine $n$-plane parallel to $\partial H$. Equivalently, there is a constant $c\ge0$ such that
\[
\langle F(x)-a_0,\mathsf n\rangle=c
\qquad(x\in M).
\]
\end{theorem}
\begin{proof}
With this flatness input at our disposal, we write $F(M)=a+P_0$ for an $n$-dimensional linear subspace $P_0$, as provided by Theorem~\ref{ch06:theorem:bernstein-rigidity-stable-minimal}. The half-space assumption becomes
\begin{equation}\label{ch06:equation:plane_halfspace_inequality}
\langle a-a_0,\mathsf n\rangle+\langle p,\mathsf n\rangle\ge0
\qquad(p\in P_0).
\end{equation}
Let $b=P_{P_0}\mathsf n$ be the orthogonal projection of $\mathsf n$ onto $P_0$. For every $p\in P_0$, the following holds:
\[
\langle p,\mathsf n\rangle=\langle p,b\rangle .
\]
If $b\ne0$, choose $p_t=-t b/|b|$ with $t>0$. Since $p_t\in P_0$, substitution into \eqref{ch06:equation:plane_halfspace_inequality} yields
\[
0\le \langle a-a_0,\mathsf n\rangle+\langle p_t,b\rangle
=\langle a-a_0,\mathsf n\rangle-t|b|.
\]
The right-hand side tends to $-\infty$ as $t\to+\infty$, which is impossible. Hence $b=0$, and therefore $\langle p,\mathsf n\rangle=0$ for every $p\in P_0$. Substitution into \eqref{ch06:equation:plane_halfspace_inequality} now yields
\[
\langle F(x)-a_0,\mathsf n\rangle
=\langle a-a_0,\mathsf n\rangle=:c\ge0.
\]
The identity $\langle p,\mathsf n\rangle=0$ for all $p\in P_0$ can also be expressed using the unit normal $\nu_0$ to $P_0$. Since
\[
b=P_{P_0}\mathsf n
=\mathsf n-\langle\mathsf n,\nu_0\rangle\nu_0,
\]
the condition $b=0$ implies $\mathsf n=\langle\mathsf n,\nu_0\rangle\nu_0$. Taking norms yields $|\langle\mathsf n,\nu_0\rangle|=1$, and therefore $\mathsf n=\pm\nu_0$. Consequently, this yields:
\[
P_0=\{p:\langle p,\mathsf n\rangle=0\},
\]
which is precisely the direction of $\partial H$. This completes the proof that $F(M)$ is parallel to the half-space boundary.
\end{proof}

\begin{theorem}\label{ch06:thm:calabi1-stable}
Every smooth, connected, complete, two-sided stable minimal immersion $F:(M^n,g)\to\mathbb R^{n+1}$ with $2\le n\le6$ has unbounded image.
\end{theorem}
\begin{proof}
Theorem~\ref{ch06:theorem:bernstein-rigidity-stable-minimal} yields $F(M)=a+P_0$, and Corollary~\ref{ch06:corr:stable-proper} shows that $F$ is a diffeomorphism onto this plane. Choose a unit vector $v\in P_0$ and put
\[
x_0=F^{-1}(a),
\qquad
x_t=F^{-1}(a+tv)
\qquad(t\ge0).
\]
Such points exist and are unique because $a+tv\in a+P_0=F(M)$. The distance identity in Corollary~\ref{ch06:corr:stable-proper} yields the exact formula
\begin{equation}\label{ch06:equation:stable_ray_distance}
d_g(x_t,x_0)=|F(x_t)-F(x_0)|=|tv|=t .
\end{equation}
Moreover, the reverse triangle inequality yields
\[
|F(x_t)|=|a+tv|\ge t-|a|,
\]
which already tends to $+\infty$.

For a quantitative contradiction, suppose there were $R<+\infty$ such that $F(M)\subset B_R(0)$. Then both $F(x_t)$ and $F(x_0)$ would belong to that ball, and hence
\[
t=|F(x_t)-F(x_0)|
\le|F(x_t)|+|F(x_0)|<2R
\]
for every $t\ge0$. Choosing $t>2R$ contradicts this inequality. Therefore no such $R$ exists, and $F(M)$ is unbounded. Equation~\eqref{ch06:equation:stable_ray_distance} also shows that the unbounded ambient ray corresponds to an unbounded intrinsic family in $M$.
\end{proof}

\begin{proposition}\label{ch06:lem:nonproper-blowup-cone}
Let $F:(M,g)\to\mathbb R^{n+1}$ be a complete nonproper immersion and fix $x_0\in M$. Then there is a sequence $\{x_j\}\subset M$ such that
\[
d_g(x_0,x_j)\longrightarrow+\infty,
\qquad
\sup_j|F(x_j)|<+\infty .
\]
If, in addition, $F$ is two-sided, stable and minimal and $2\le n\le6$, then no such nonproper immersion exists.
\end{proposition}
\begin{proof}
Nonproperness supplies a compact set $K\subset\mathbb R^{n+1}$ for which $S=F^{-1}(K)$ is not compact. Since $F$ is continuous and $K$ is closed, $S$ is closed in $M$. Completeness and Hopf--Rinow imply that every closed intrinsic ball
\[
\overline B_j^g(x_0)=\{x\in M:d_g(x_0,x)\le j\}
\]
is compact. If $S$ were contained in $\overline B_{j_0}^g(x_0)$ for some $j_0$, then $S$ would be a closed subset of a compact set and hence compact, contrary to its definition. Therefore
\[
S\setminus\overline B_j^g(x_0)\ne\varnothing
\qquad\text{for every }j\in\mathbb N .
\]
Choose $x_j$ in this nonempty difference. By construction, the following holds:
\[
d_g(x_0,x_j)>j,
\qquad F(x_j)\in K .
\]
The first relation implies $d_g(x_0,x_j)\to+\infty$, not merely that the distances are unbounded along an unspecified subsequence. Compactness of $K$ supplies $C_K=\sup_{y\in K}|y|<+\infty$, and hence
\[
\sup_j|F(x_j)|\le C_K .
\]
This proves the first assertion.

Under the additional stability and dimensional hypotheses, Corollary~\ref{ch06:corr:stable-proper} states that $F$ is proper. Thus $S=F^{-1}(K)$ must be compact for every compact $K$, directly contradicting the nonproperness used to construct the sequence. Equivalently, a compact $S$ cannot contain a sequence with $d_g(x_0,x_j)>j$ for every $j$, because such a sequence could have no convergent subsequence in $S$. Hence no complete two-sided stable minimal immersion in the stated range is nonproper.
\end{proof}

\begin{theorem}\label{ch06:thm:calabi2-stable}
Let $F:(M^n,g)\to\mathbb R^{n+1}$ be a smooth, connected, complete, two-sided stable minimal immersion with $2\le n\le6$, and write $F(M)=a+P_0$ for an $n$-dimensional linear subspace $P_0$. For every $(n-1)$-dimensional linear subspace $V\subset\mathbb R^{n+1}$ satisfying
\begin{equation}\label{ch06:equation:projection_nondegeneracy}
\dim P_V(P_0)\ge1,
\end{equation}
the orthogonal projection $P_V(F(M))$ is unbounded. If $3\le n\le6$, condition \eqref{ch06:equation:projection_nondegeneracy} holds for every such $V$. If $n=2$, it is equivalent to $P_0\ne V^\perp$.
\end{theorem}
\begin{proof}
Since $F(M)=a+P_0$ and $P_V$ is linear, one has:
\[
P_V(F(M))=P_V(a)+P_V(P_0).
\]
The kernel of the restriction $P_V|_{P_0}$ is $P_0\cap V^\perp$, and rank--nullity yields the exact formula
\begin{equation}\label{ch06:equation:projection_rank_nullity}
\dim P_V(P_0)
=n-\dim(P_0\cap V^\perp).
\end{equation}
Under \eqref{ch06:equation:projection_nondegeneracy}, choose a unit vector $v\in P_V(P_0)$ and then choose $p\in P_0$ such that $P_Vp=v$. For every $t\ge0$, $a+tp\in F(M)$, and
\[
P_V(a+tp)=P_V(a)+tv.
\]
The reverse triangle inequality yields
\[
|P_V(a+tp)|\ge t|v|-|P_V(a)|=t-|P_V(a)|.
\]
The right-hand side tends to $+\infty$, proving unboundedness.

It remains to determine when \eqref{ch06:equation:projection_nondegeneracy} is automatic. Since $\dim V=n-1$ in the $(n+1)$-dimensional ambient space, $\dim V^\perp=2$. The Grassmann dimension formula yields
\begin{equation}\label{ch06:equation:projection_grassmann}
\begin{aligned}
\dim(P_0\cap V^\perp)
&=\dim P_0+\dim V^\perp-\dim(P_0+V^\perp)\\
&=n+2-\dim(P_0+V^\perp).
\end{aligned}
\end{equation}
There are exactly two possibilities.

\textit{Case 1: $V^\perp\subset P_0$.} Then $P_0+V^\perp=P_0$, and \eqref{ch06:equation:projection_grassmann} yields
\[
\dim(P_0\cap V^\perp)=2,
\qquad
\dim P_V(P_0)=n-2 .
\]
For $n\ge3$, this rank is at least one. For $n=2$, it is zero and the projection is constant.

\textit{Case 2: $V^\perp\not\subset P_0$.} The sum $P_0+V^\perp$ strictly contains the hyperplane $P_0$. Because a hyperplane is maximal among proper linear subspaces, the sum must equal $\mathbb R^{n+1}$. Hence \eqref{ch06:equation:projection_grassmann} yields
\[
\dim(P_0\cap V^\perp)=n+2-(n+1)=1,
\qquad
\dim P_V(P_0)=n-1\ge1 .
\]
Thus the projection is nondegenerate in this case for every $n\ge2$.

Combining the two cases proves that \eqref{ch06:equation:projection_nondegeneracy} holds for every $V$ when $3\le n\le6$. When $n=2$, the only degenerate possibility is Case 1, namely $V^\perp=P_0$; therefore nondegeneracy is equivalent to $P_0\ne V^\perp$. The exceptional case is genuine: if $V=\operatorname{span}\{e_1\}$ and $P_0=V^\perp=\operatorname{span}\{e_2,e_3\}$, then
\[
P_V(F(M))=P_V(a+P_0)=\{P_V(a)\},
\]
which is bounded. Hence condition \eqref{ch06:equation:projection_nondegeneracy} cannot be removed when $n=2$. This completes the theorem.
\end{proof}

\begin{theorem}\label{ch06:thm:unified-stable-rigidity}
For a smooth, connected, complete, two-sided stable minimal immersion $F:(M^n,g)\to\mathbb R^{n+1}$ with $2\le n\le6$, the following conclusions hold:
\begin{enumerate}
\item $A\equiv0$ and $F(M)$ is an affine $n$-plane;
\item $F$ is proper and $|F(x)-F(x_0)|=d_g(x_0,x)$;
\item $F(M)$ is unbounded;
\item if $F(M)$ lies in a half-space, it is parallel to the boundary of that half-space;
\item for every $(n-1)$-dimensional linear subspace $V$, $P_V(F(M))$ is an affine subspace of $V$ whose dimension is $\dim P_V(P_0)$, where $F(M)=a+P_0$.
\end{enumerate}
\end{theorem}
\begin{proof}
We begin with the cited flatness input. Theorem~\ref{ch06:theorem:bernstein-rigidity-stable-minimal} yields $A\equiv0$ and supplies $a\in\mathbb R^{n+1}$ and an $n$-dimensional linear subspace $P_0$ such that
\begin{equation}\label{ch06:equation:unified_flat_image}
F(M)=a+P_0.
\end{equation}
This proves the first conclusion.

For the second conclusion, Corollary~\ref{ch06:corr:stable-proper} applies with exactly the same smoothness, connectedness, completeness, two-sidedness, stability, and dimensional hypotheses. It shows that $F$ is a diffeomorphism onto $a+P_0$ and that
\[
F^{-1}(K)\ \text{is compact for every compact }K\subset\mathbb R^{n+1},
\qquad
|F(x)-F(x_0)|=d_g(x,x_0).
\]
These are respectively the definition of properness and the asserted distance identity.

For unboundedness, choose a unit vector $v\in P_0$. Equation~\eqref{ch06:equation:unified_flat_image} implies $a+tv\in F(M)$ for every $t\ge0$. Therefore
\[
\sup_{y\in F(M)}|y|
\ge |a+tv|\ge t-|a|
\]
for every $t$, and the right-hand side is unbounded. This is the conclusion of Theorem~\ref{ch06:thm:calabi1-stable}.

If $F(M)$ is contained in
\[
H=\{y:\langle y-a_0,\mathsf n\rangle\ge0\},
\qquad |\mathsf n|=1,
\]
Theorem~\ref{ch06:thm:half-space-stable} applies. Its conclusion is a constant $c\ge0$ such that
\[
\langle F(x)-a_0,\mathsf n\rangle=c
\qquad(x\in M).
\]
Thus $F(M)$ lies in the translate $\{y:\langle y-a_0,\mathsf n\rangle=c\}$, which is parallel to $\partial H$.

Finally, linearity of $P_V$ and \eqref{ch06:equation:unified_flat_image} yield
\[
P_V(F(M))=P_V(a)+P_V(P_0).
\]
Since $P_V(P_0)$ is a linear subspace, the projected set is an affine subspace of $V$. The kernel of the restricted linear map $P_V|_{P_0}$ is
\[
\{p\in P_0:P_Vp=0\}=P_0\cap V^\perp .
\]
Rank--nullity therefore yields the exact dimension formula
\[
\begin{aligned}
\dim P_V(P_0)
&=\operatorname{rank}(P_V|_{P_0})\\
&=\dim P_0-\dim\ker(P_V|_{P_0})\\
&=n-\dim(P_0\cap V^\perp).
\end{aligned}
\]
This proves the fifth conclusion. If, additionally, $\dim P_V(P_0)\ge1$, Theorem~\ref{ch06:thm:calabi2-stable} shows that the projected affine subspace is unbounded; the present theorem does not need that additional nondegeneracy to identify its dimension.
\end{proof}

\begin{corollary}\label{ch06:corr:singular-stable-unbounded}
Let $C(\Sigma)$ be a smooth $n$-dimensional minimal cone away from its vertex, with $n>2$ and compact link $\Sigma$, and let $\varepsilon>0$ and $R>1$. Then
\[
\int_{C(\Sigma)\cap B_\varepsilon}r^{-2}dV
=\frac{\mathcal H^{n-1}(\Sigma)}{n-2}\varepsilon^{n-2}<+\infty,
\]
whereas
\[
\int_{C(\Sigma)\cap(B_R\setminus B_1)}r^{2-n}|A|^2dV
=c_\Sigma\log R,
\qquad
c_\Sigma=\int_\Sigma|A_\Sigma|^2d\sigma .
\]
If $\Sigma$ is nonflat, then $c_\Sigma>0$ and the second integral diverges logarithmically despite finiteness of the first integral.
\end{corollary}
\begin{proof}
On the cone, the polar representation $y=s\sigma$ yields the volume element
\begin{equation}\label{ch06:equation:singular_cone_volume_element_local}
dV_C=s^{n-1}ds\,d\sigma,
\qquad 0<s<\varepsilon .
\end{equation}
Since $n>2$, direct integration yields the first identity:
\begin{equation}\label{ch06:equation:singular_cone_weighted_area_local}
\begin{aligned}
\int_{C(\Sigma)\cap B_\varepsilon}r^{-2}dV
&=\int_\Sigma\int_0^\varepsilon s^{n-3}ds\,d\sigma\\
&=\frac{\mathcal H^{n-1}(\Sigma)}{n-2}\varepsilon^{n-2}<+\infty .
\end{aligned}
\end{equation}
Compactness of $\Sigma$ makes the angular factor finite. Corollary~\ref{ch06:corollary:divergent-integral-nonremovable-singularity}, applied with $R>1$, proves the second identity.

If $\Sigma$ is nonflat, there is $\sigma_0\in\Sigma$ with $|A_\Sigma(\sigma_0)|>0$. Continuity supplies a relatively open neighborhood $U\subset\Sigma$ of $\sigma_0$ and a constant $\delta>0$ such that
\[
|A_\Sigma(\sigma)|^2\ge\delta
\qquad(\sigma\in U).
\]
Consequently, this yields:
\[
c_\Sigma
\ge\int_U|A_\Sigma|^2d\sigma
\ge\delta\,\mathcal H^{n-1}(U)>0 .
\]
Substitution into the second identity yields
\[
\int_{C(\Sigma)\cap(B_R\setminus B_1)}r^{2-n}|A|^2dV
=c_\Sigma\log R\longrightarrow+\infty .
\]
More quantitatively, if the left-hand side were bounded by a constant $C_0$ independently of $R$, then
\[
0<c_\Sigma\le\frac{C_0}{\log R}
\]
for every $R>1$; letting $R\to\infty$ would be impossible. By contrast, the first identity remains the same finite number for every fixed $\varepsilon$, independently of $c_\Sigma$. Thus finiteness of weighted area does not detect the nonzero link coefficient, while the critical energy grows logarithmically with a slope equal to $c_\Sigma$.
\end{proof}

\section{Scope of the Weighted Method and Open Problems}\label{ch06:section:open_problems_comparison}

The preceding results separate exact weighted calculations from external classification inputs. This final section records that separation and situates the remaining nonstable problems without presenting them as consequences of the weighted identities.

\begin{conjecture}\label{ch06:conjecture:8-20-bounded-minimal-hypersurface-n-greater-3}
For every integer $n\ge4$, there exists a smooth complete immersed minimal hypersurface $M^n\to\mathbb R^{n+1}$ whose image is contained in a bounded ambient ball.
\end{conjecture}

The statement is retained as an open immersed problem. Theorem~\ref{ch06:thm:calabi1-stable} concerns the stable, two-sided range $2\le n\le6$ and does not address this generality.

\begin{conjecture}\label{ch06:conjecture:8-21-contractible-embedded-minimal-unbounded}
Every complete contractible embedded minimal hypersurface in Euclidean space is unbounded.
\end{conjecture}

No contractibility or embeddedness assumption is needed in the stable low-dimensional conclusion of Theorem~\ref{ch06:thm:calabi1-stable}; that conclusion is not a resolution of the nonstable conjecture stated here.

\begin{conjecture}\label{ch06:conjecture:8-22-contractible-embedded-minimal-proper}
Every complete contractible embedded minimal hypersurface in Euclidean space is properly embedded.
\end{conjecture}

Corollary~\ref{ch06:corr:stable-proper} establishes properness for complete two-sided stable immersions in dimensions $2\le n\le6$. The higher-dimensional nonproper embedded examples constructed by Aryan--McWeeney have infinite genus and infinitely many ends, and therefore do not decide the contractible formulation above \cite[Section~1]{ch06:AryanMcWeeney2026}. Their bounded-curvature unboundedness theorem and the finite-$b_2$ properness theorem with Tinaglia further illustrate why curvature and topology must be specified separately \cite{ch06:AryanMcWeeney2026,ch06:AryanMcWeeneyTinaglia2026}.

\label{ch06:subsection:asymptotic_cone_comparison}

\begin{proof}[Proof of Theorem~\ref{ch06:theorem:weighted-A-integral-intro}]
Our first step is to compute the energy on one dyadic annulus. On $A=\{1\le|y|\le2\}$, scaling yields
\begin{equation}
M_\rho=\rho^{-1}M,
\qquad
D(\rho)=\mathcal E(2\rho)-\mathcal E(\rho)
=\int_{M\cap(B_{2\rho}\setminus B_\rho)}|x|^{2-n}|A_M(x)|^2dV_M(x).
\end{equation}
Under the change of variables $x=\rho y$, the second fundamental form and the volume measure satisfy
\begin{equation}
|A_M(\rho y)|^2=\rho^{-2}|A_{M_\rho}(y)|^2,
\qquad
dV_M(\rho y)=\rho^n dV_{M_\rho}(y).
\end{equation}
Also $|x|^{2-n}=\rho^{2-n}|y|^{2-n}$. Therefore all powers of $\rho$ cancel, but the angular weight $|y|^{2-n}$ remains:
\begin{equation}
\begin{aligned}
D(\rho)
&=\int_{M_\rho\cap A}
\rho^{2-n}|y|^{2-n}\,
\rho^{-2}|A_{M_\rho}(y)|^2\,
\rho^n dV_{M_\rho}(y)\\
&=\int_{M_\rho\cap A}|y|^{2-n}|A_{M_\rho}(y)|^2dV_{M_\rho}(y).
\end{aligned}
\end{equation}
The annulus $A$ is compact in $\mathbb R^{n+1}\setminus\{0\}$, and $|y|^{2-n}$ is smooth and bounded on $A$. To make the convergence of the integrals explicit, cover $C(\Sigma)\cap A$ by finitely many graphical charts. In each chart, the $C^2$ convergence allows us to write
\begin{equation}
dV_{M_\rho}=J_\rho\,dV_C,
\qquad
J_\rho\longrightarrow1
\quad\text{uniformly on the chart},
\end{equation}
and $|A_{M_\rho}|^2\to|A_C|^2$ uniformly. Set
\begin{equation}
D_C=\int_{C(\Sigma)\cap A}|y|^{2-n}|A_C|^2dV_C .
\end{equation}
The metric and volume convergence can be seen directly in one such graphical chart. If the chart is parametrized by $z\in C$ and the graph is $G_\rho(z)=z+u_\rho(z)\nu(z)$, set
\begin{equation}
\epsilon_\rho=\|u_\rho\|_{C^2(\overline U)}
\end{equation}
on a fixed relatively compact chart $U\subset A$. With the convention $\overline\nabla_{e_i}\nu=-A_i^je_j$, the graph tangents are
\begin{equation}
dG_\rho(e_i)=e_i+(e_iu_\rho)\nu-u_\rho A_i^je_j .
\end{equation}
Hence the induced metric components satisfy
\begin{equation}
(g_\rho)_{ij}
=g_{ij}-2u_\rho A_{ij}
+(e_iu_\rho)(e_ju_\rho)
+u_\rho^2A_i^kA_{jk}.
\end{equation}
On the fixed compact chart, all coefficients of $g$ and $A$ are bounded. Therefore
\begin{equation}
(g_\rho)_{ij}=g_{ij}+O(\epsilon_\rho),
\qquad
J_\rho=\sqrt{\frac{\det(g_\rho)}{\det g}}
=1+O(\epsilon_\rho).
\end{equation}
The second fundamental form is computed from the same tangent vectors, one additional normal derivative, and the inverse induced metric. Since the inverse metric differs from $g^{-1}$ by $O(\epsilon_\rho)$, the full $C^2$ graph formula yields
\begin{equation}
A_{M_\rho}=A_C+O(\epsilon_\rho),
\qquad
|A_{M_\rho}|^2=|A_C|^2+O(\epsilon_\rho).
\end{equation}
These pointwise estimates are uniform on the chart. Taking the maximum of the constants over the finite graphical cover reduces both convergence statements to $\epsilon_\rho\to0$.

If $K_A$ is an upper bound for $|y|^{2-n}$ on $A$, then, for all sufficiently large $\rho$, one has:
\begin{equation}
\begin{aligned}
|D(\rho)-D_C|
\le{}&K_A\int_{C(\Sigma)\cap A}
\bigl||A_{M_\rho}|^2-|A_C|^2\bigr|J_\rho\,dV_C\\
&+K_A\int_{C(\Sigma)\cap A}|A_C|^2|J_\rho-1|\,dV_C .
\end{aligned}
\end{equation}
Both terms tend to zero by uniform convergence and finiteness of the limiting area and curvature integrals. Hence
\begin{equation}
D(\rho)\longrightarrow D_C
\qquad(\rho\to\infty).
\end{equation}
For a cone, write $y=s\sigma$, where $s=|y|$ and $\sigma\in\Sigma$. Then
\begin{equation}
|A_C(s\sigma)|^2=s^{-2}|A_\Sigma(\sigma)|^2,
\qquad
dV_C=s^{n-1}ds\,d\sigma .
\end{equation}
Substitution into the limiting integral yields
\begin{equation}
\begin{aligned}
\int_{C(\Sigma)\cap A}|y|^{2-n}|A_C|^2dV_C
&=\int_1^2\int_\Sigma
s^{2-n}s^{-2}|A_\Sigma(\sigma)|^2s^{n-1}
\,d\sigma\,ds\\
&=\left(\int_\Sigma|A_\Sigma|^2d\sigma\right)
\int_1^2\frac{ds}{s}\\
&=c_\Sigma\log2 .
\end{aligned}
\end{equation}
The coefficient $c_\Sigma$ is finite: $|A_\Sigma|^2$ is continuous on the compact link $\Sigma$, and hence
\begin{equation}
0\le c_\Sigma
\le\bigl(\sup_\Sigma|A_\Sigma|^2\bigr)\mathcal H^{n-1}(\Sigma)<+\infty .
\end{equation}
In particular, $D_C=c_\Sigma\log2$ is a finite real number.
Define $\eta_\rho=D(\rho)-c_\Sigma\log2$. The convergence of $D(\rho)$ proved above yields $\eta_\rho\to0$. Since $\mathcal E(1)=0$, summing over dyadic annuli yields
\begin{equation}
\mathcal E(2^K)
=\sum_{k=0}^{K-1}D(2^k)
=Kc_\Sigma\log2+\sum_{k=0}^{K-1}\eta_{2^k}.
\end{equation}
For every $\delta>0$, choose $k_0$ such that $|\eta_{2^k}|<\delta$ for $k\ge k_0$. Then
\begin{equation}
\left|\sum_{k=0}^{K-1}\eta_{2^k}\right|
\le\sum_{k=0}^{k_0-1}|\eta_{2^k}|+(K-k_0)\delta
\end{equation}
for $K>k_0$. Dividing by $K$ yields
\begin{equation}
\left|\frac1K\sum_{k=0}^{K-1}\eta_{2^k}\right|
\le\frac1K\sum_{k=0}^{k_0-1}|\eta_{2^k}|
+\frac{K-k_0}{K}\delta .
\end{equation}
The first term tends to zero because $k_0$ and its numerator are fixed. Taking $\limsup_{K\to\infty}$ therefore yields
\begin{equation}
\limsup_{K\to\infty}
\left|\frac1K\sum_{k=0}^{K-1}\eta_{2^k}\right|\le\delta .
\end{equation}
Since $\delta>0$ is arbitrary, the Ces\`aro average tends to zero. This proves
\begin{equation}\label{ch06:equation:dyadic_critical_energy}
\mathcal E(2^K)=Kc_\Sigma\log2+o(K).
\end{equation}
We now pass from dyadic radii to a general radius. Write
\begin{equation}
K=\lfloor\log_2R\rfloor,
\qquad s=\frac{R}{2^K}\in[1,2).
\end{equation}
The final partial annulus satisfies
\begin{equation}
\mathcal E(R)-\mathcal E(2^K)
=\int_{M\cap(B_R\setminus B_{2^K})}r^{2-n}|A|^2dV .
\end{equation}
After dilation by $2^{-K}$, its domain is contained in the fixed compact annulus $A$. More precisely, the same change of variables used for $D(\rho)$ yields
\begin{equation}
\mathcal E(2^Ks)-\mathcal E(2^K)
=\int_{M_{2^K}\cap\{1\le|y|\le s\}}
|y|^{2-n}|A_{M_{2^K}}|^2dV_{M_{2^K}} .
\end{equation}
The uniform graphical convergence on $A$ yields constants $\rho_0>0$ and $C_A>0$ such that
\begin{equation}
\sup_{\rho\ge\rho_0}
\int_{M_\rho\cap A}|y|^{2-n}|A_{M_\rho}|^2dV_{M_\rho}
\le C_A .
\end{equation}
For every sufficiently large $K$ and every $s\in[1,2)$, the partial annulus is contained in $A$ and the integrand is nonnegative. Therefore
\begin{equation}
0\le\mathcal E(R)-\mathcal E(2^K)\le C_A
\end{equation}
for all sufficiently large $K$. Combining this bound with \eqref{ch06:equation:dyadic_critical_energy} yields
\begin{equation}
\mathcal E(R)=c_\Sigma K\log2+o(K)+O(1).
\end{equation}
On the other hand, we have:
\begin{equation}
\log R=K\log2+\log s,
\qquad 0\le\log s<\log2 .
\end{equation}
Hence
\begin{equation}
\frac{K\log2}{\log R}=1-\frac{\log s}{\log R}\longrightarrow1,
\qquad
\frac{o(K)}{\log R}
=\frac{o(K)}K\frac{K}{\log R}=o(1),
\qquad
\frac{O(1)}{\log R}=o(1).
\end{equation}
It follows that $\mathcal E(R)/\log R\to c_\Sigma$, which is equivalent to
\begin{equation}
\mathcal E(R)=(c_\Sigma+o(1))\log R .
\end{equation}
Finally, if $\limsup_{R\to\infty}\mathcal E(R)<+\infty$, we deduce from division by $\log R$ that $c_\Sigma=0$.
More explicitly, suppose $c_\Sigma>0$. The asymptotic formula with error tolerance $c_\Sigma/2$ supplies $R_0>1$ such that
\begin{equation}
\mathcal E(R)\ge\frac{c_\Sigma}{2}\log R
\qquad(R\ge R_0).
\end{equation}
The right-hand side tends to $+\infty$, contradicting boundedness of $\limsup_R\mathcal E(R)$. Hence $c_\Sigma=0$. Since $|A_\Sigma|^2$ is nonnegative and continuous, its integral can vanish only when $A_\Sigma\equiv0$. The cone consequently has $A_C=0$ away from the vertex.
\end{proof}

\begin{theorem}\label{ch06:corollary:divergent-integral-unstable-cone-intro}
For any smooth $n$-dimensional minimal cone $C(\Sigma)$ with compact smooth link $\Sigma$ and $n>2$, and for every $\varepsilon>0$, one has:
\[
\int_{C(\Sigma)\cap B_\varepsilon}r^{-2}dV
=\frac{\mathcal H^{n-1}(\Sigma)}{n-2}\varepsilon^{n-2}<+\infty .
\]
\end{theorem}

\begin{proof}
On $C(\Sigma)\setminus\{0\}$, write $y=r\sigma$ with $\sigma\in\Sigma$. The cone parametrization $(r,\sigma)\mapsto r\sigma$ has one radial derivative of norm $dr$ and $n-1$ tangential derivatives scaled by $r$; hence the induced volume element is
\begin{equation}
dV=r^{n-1}dr\,d\sigma .
\end{equation}
Equivalently, if $g_\Sigma$ is the link metric, the cone metric and its determinant satisfy
\begin{equation}
g_C=dr^2+r^2g_\Sigma,
\qquad
\sqrt{\det g_C}=r^{n-1}\sqrt{\det g_\Sigma}.
\end{equation}
Integrating $\sqrt{\det g_C}\,dr\,d\sigma$ therefore produces precisely the displayed volume element, with no additional angular Jacobian.
Compactness of $\Sigma$ implies $|\Sigma|:=\mathcal H^{n-1}(\Sigma)<+\infty$. Multiplication by $r^{-2}$ yields the exact radial identity
\begin{equation}
r^{-2}dV=r^{n-3}dr\,d\sigma .
\end{equation}
Fubini's theorem therefore yields
\begin{equation}
\begin{aligned}
\int_{C(\Sigma)\cap B_\varepsilon}r^{-2}dV
&=\int_0^\varepsilon\int_\Sigma
r^{-2}r^{n-1}d\sigma dr\\
&=\mathcal H^{n-1}(\Sigma)\int_0^\varepsilon r^{n-3}dr\\
&=\frac{\mathcal H^{n-1}(\Sigma)}{n-2}\varepsilon^{n-2}.
\end{aligned}
\end{equation}
The improper radial integral is interpreted as
\begin{equation}
\int_0^\varepsilon r^{n-3}dr
=\lim_{\delta\downarrow0}
\left[\frac{r^{n-2}}{n-2}\right]_\delta^\varepsilon
=\frac{\varepsilon^{n-2}}{n-2}
-\lim_{\delta\downarrow0}\frac{\delta^{n-2}}{n-2}
=\frac{\varepsilon^{n-2}}{n-2},
\end{equation}
because $n-2>0$. This computation depends only on the radial dimension of the cone and does not require the link to be flat.
\end{proof}

Theorem~\ref{ch06:theorem:weighted-A-integral-intro} converts $C^2_{\mathrm{loc}}$ asymptotic geometry into an exact logarithmic energy asymptotic whose coefficient is the total squared curvature of the link. For area-minimizing hypersurfaces asymptotic to strongly integrable quadratic cones, Simon--Solomon and Edelen--Spolaor obtained structural classifications involving the cone and its associated foliation \cite{ch07:EdelenSpolaor2023}. Our contribution addresses the quantitative energy observable: it applies under the stated $C^2_{\mathrm{loc}}$ hypotheses, identifies the coefficient $c_\Sigma$, and controls every dyadic scale as well as the final partial annulus. The classification problem and the energy-asymptotic problem are therefore complementary, and the latter is solved here without imposing strong integrability or area minimization.

\begin{remark}\label{ch06:subsection:radial_weight_limitations}
The Hardy inequality uses $\Delta w=2n$ and $|\nabla w|^2\le4w$; it does not require a two-sided intrinsic--extrinsic distance estimate. On a cone, polar coordinates yield
\[
r^{-2}dV=r^{n-3}dr\,d\sigma,
\qquad
r^{2-n}|A_C|^2dV
=|A_\Sigma|^2\frac{dr}{r}\,d\sigma .
\]
The first radial power is integrable at $r=0$ when $n>2$, while the second produces the logarithm whenever $c_\Sigma>0$. Weighted area finiteness therefore cannot replace the multiplicity-one flat-proximity hypothesis in Allard regularity, whereas critical curvature energy provides a quantitative obstruction to a nonflat asymptotic link.
\end{remark}

\begin{remark}\label{ch06:subsection:independent_weighted_energy_problem}
Lemma~\ref{ch06:lemma:weighted-liouville-harmonic} requires nonnegative Ricci curvature, lower volume growth, and finite weighted energy. These hypotheses are stated on an abstract complete manifold and are not deduced from stability of a minimal immersion. An application to stable Bernstein through this lemma would first have to verify those geometric and analytic hypotheses without using flatness. The results proved here instead concern the weighted Hardy constant, explicit weighted integrability under decay and area hypotheses, and the critical energy of an asymptotic cone.

\end{remark}

\chapter[Weighted Regularity and Curvature Defects]{Weighted Regularity and Scale-Normalized Curvature Defects for Stable Minimal Hypersurfaces with Isolated Conical Singularities}
\label{chap:conical-defects}
\setcounter{hypothesis}{0}
 
\vspace{0.8em}
\begin{paperabstract}
In this paper, we introduce the scale-normalized radial curvature defect
\[
\mathcal D_q(M;R)=R^{q+2-n}\int_{M\cap B_R}|r|^{-q}|A|^2\,dV_g .
\]
For a nonflat exact minimal cone, $\mathcal D_q$ is a positive constant independent of $R$ when $q<n-2$, diverges logarithmically when $q=n-2$, and diverges as a power when $q>n-2$; for a flat cone, $\mathcal D_q(C;R)=0$ for every $q$. More generally, for every $p>0$, the normalized moment $\mathcal D_{q,p}$ has the critical exponent $q=n-p$. Finite renormalization recovers the link energy in all three regimes, including a lower-cutoff power normalization in the supercritical case. Under conic asymptotics, finiteness at the critical exponent is equivalent to flatness of the link. No nonflat cone has finite global weighted $L^p$ curvature over both ends, and an analogous tail trichotomy holds on asymptotically conical ends. We prove the corresponding $O(R^\alpha)$ asymptotic formulas for $C^{2,\alpha}$-conical hypersurfaces and a logarithmically renormalized link invariant at the critical exponent. For the original weight $|r|^{-2}$ in dimensions $n>4$, the unnormalized integral can tend to zero for every nonflat cone, whereas the normalized defect detects the nonflat link. At $q=n-2$, finiteness of the integral forces the link to be flat, explaining the geometric content of the scale-invariant small-energy condition. Clifford cones provide explicit nonzero values, including the stable seven-dimensional Simons cone. These results yield a unified scale-normalized framework for weighted curvature analysis near isolated conical singularities.
\vskip2mm
\noindent\textbf{Keywords:} Minimal hypersurfaces; isolated conical singularity; radial weight; normalized curvature defect; logarithmic renormalization; Simons cone
\end{paperabstract}

\noindent{\small 2020 \textit{Mathematics Subject Classification}: 53A10, 53C42, 49Q20.\par}

\section{Introduction}\label{ch07:section:introduction}

In this paper, our purpose is to combine scale-normalized curvature moments with the regularity and rigidity results that they genuinely imply.

\subsection{Research background}\label{ch07:subsection:research-background}
Minimal cones provide the local models for isolated singularities. If $C^n$ has link $\Sigma\subset S^n$, then
\begin{equation}\label{ch07:equation:intro-cone-model}
|A_C|^2(t\omega)=t^{-2}|A_\Sigma|^2(\omega),
\qquad dV_C=t^{n-1}dt\,d\sigma .
\end{equation}
This formula separates regularity near a singular point, stability of the model cone, and the radial curvature invariant of its link. We follow these subjects in chronological order within each research line, with the four landmark theorems placed at their respective stages. Before stating Allard's theorem, we fix the measure-theoretic notation used in its mass ratio.
\begin{definition}Write $G_n(\mathbb R^{n+1})=\mathbb R^{n+1}\times G(n+1,n)$, where $G(n+1,n)$ is the Grassmannian of $n$-dimensional linear subspaces of $\mathbb R^{n+1}$. For an integral $n$-varifold $V$ in $\mathbb R^{n+1}$, its weight measure $\|V\|$ is defined by
\begin{equation}\label{ch07:equation:background-varifold-weight-measure}
\|V\|(E)
:=V\bigl(\{(y,S)\in G_n(\mathbb R^{n+1}):y\in E\}\bigr)
\end{equation}
for every Borel set $E\subset\mathbb R^{n+1}$. In particular,
\begin{equation}\label{ch07:equation:background-varifold-ball-mass}
\|V\|(B_\rho(x))
=V\bigl(\{(y,S)\in G_n(\mathbb R^{n+1}):y\in B_\rho(x)\}\bigr)
\end{equation}
is the total weight of $V$ over the open ball $B_\rho(x)$. If $V$ is represented by an $n$-rectifiable set $\mathcal M$ with locally $\mathcal H^n$-integrable positive integer multiplicity $\theta$, then equivalently
\begin{equation}\label{ch07:equation:background-varifold-ball-mass-rectifiable}
\|V\|(B_\rho(x))
=\int_{\mathcal M\cap B_\rho(x)}\theta(y)\,d\mathcal H^n(y).
\end{equation}\end{definition}

The classical development begins with stability and local regularity. 
In 1968, Simons proved that every stable minimal cone with smooth link in dimensions at most six is a hyperplane \cite{ch08:Simons1968}. In the same work, he proved that the seven-dimensional Simons cone is stable on the punctured cone.
Simons' classification, by contrast, is formulated through the stability quadratic form
\begin{equation}\label{ch07:equation:organic-background-stability-form}
Q_C(\varphi)=\int_C\left(|\nabla\varphi|^2-|A_C|^2\varphi^2\right)dV_C .
\end{equation}
In polar coordinates, this becomes a radial Hardy problem coupled to $-\Delta_\Sigma-|A_\Sigma|^2$. The seven-dimensional example
\[
C_8=\left\{(u,v)\in\mathbb R^4\times\mathbb R^4:|u|=|v|\right\},
\qquad |A_{C_8}|^2(t\omega)=6t^{-2},
\]
shows that stability and nonflatness are compatible in high dimensions.

The graph Bernstein problem must be distinguished from these stable-immersion theorems. Bombieri, De Giorgi, and Giusti constructed complete nonflat minimal graphs in $\mathbb R^9$ \cite{ch08:BombieriDeGiorgiGiusti1969}. Their graphs and the singular Simons cone are different geometric objects.  In addition, Allard proved the following theorem:
\begin{theorem}\label{ch07:theorem:background-allard}
Let $V$ be a stationary integral $n$-varifold with density at least one almost everywhere. There is $\varepsilon_A(n)>0$ such that if $x\in\operatorname{spt}\|V\|$ and
\begin{equation}\label{ch07:equation:intro-allard-mass-ratio}
\frac{\|V\|(B_\rho(x))}{\omega_n\rho^n}<1+\varepsilon_A(n)
\end{equation}
for some $\rho>0$, then $V$ is a smooth embedded minimal hypersurface in a neighborhood of $x$ \cite{ch08:Allard1972}.
\end{theorem}
We remark that Allard's theorem is governed by the mass ratio
\begin{equation}\label{ch07:equation:organic-background-allard-ratio}
\Theta(V,x,\rho)=\frac{\|V\|(B_\rho(x))}{\omega_n\rho^n},
\qquad
\Theta(V,x)=\lim_{\rho\downarrow0}\Theta(V,x,\rho).
\end{equation}
A smooth multiplicity-one point has density one, whereas a nonflat conical vertex has density determined by its link. Thus mass and density measure sheet multiplicity, not the second fundamental form of the link.

Schoen, Simon, and Yau supplied the stable-curvature estimates based on Simons' identity and the improved Kato inequality \cite{ch08:SchoenSimonYau1975}, which provide the analytic background for the local small-energy estimate.

The stable Bernstein line starts with the two-dimensional theorem. Do Carmo and Peng proved that complete stable minimal surfaces in $\mathbb R^3$ are planes \cite{ch07:dCP1979}.
Davini's calibration argument establishes the area-minimizing property of the Simons cone \cite{ch07:Davini2004}.
Structural refinements then addressed stable varifolds and increasingly intricate cones. Related theories measure other aspects of singularity formation. Wickramasekera characterized regularity of stable codimension-one integral varifolds through an $\alpha$-Structural Hypothesis \cite{ch10:Wick2014}. 
Engelstein, Spolaor, and Velichkov developed a logarithmic epiperimetric approach for almost area-minimizing currents \cite{ch07:EngelsteinSpolaorVelichkov2019}. 
Colombo, Edelen, and Spolaor treated polyhedral cones under their net and no-hole structural conditions \cite{ch07:ColomboEdelenSpolaor2022}. 
\begin{theorem}\label{ch07:theorem:background-hardt-simon}
If a stationary integral varifold in the unit ball satisfies the smallness, mass, and closeness hypotheses of Edelen--Spolaor's Theorem~3.1 for a minimizing quadratic cone, then its support in the half ball is a $C^{1,\alpha}$ perturbation of either the cone itself or a leaf of the associated foliation \cite{ch07:EdelenSpolaor2023}.
\end{theorem}

The minimizing quadratic-cone theorem describes the hypersurface itself near a model. Schematically, its alternative has the form
\begin{equation}\label{ch07:equation:organic-background-foliation}
\operatorname{spt}\|V\|\cap B_{1/2}
=\operatorname{graph}_{C}u
\quad\text{or}\quad
\operatorname{graph}_{M_s}u,
\qquad \|u\|_{C^{1,\alpha}}\le\delta ,
\end{equation}
where $M_s$ is a Hardt--Simon leaf and the precise smallness and mass hypotheses are those of Edelen--Spolaor's Theorem~3.1. This is a perturbation theorem, not a formula for a scalar link invariant.

The recent stable Bernstein and small-energy results provide the next stage. Chodosh and Li established flatness of complete, connected, two-sided stable minimal immersions in $\mathbb R^4$ \cite{ch10:ChodoshLi2024}, while
Mazet treated $\mathbb R^6$ \cite{ch05:Mazet2025}.
Edelen, Spolaor, and Velichkov subsequently formulated a symmetric log-epiperimetric inequality and its decay-growth estimate \cite{ch07:EdelenSpolaorVelichkov2024}.
Furthermore, Bellettini established the following small-energy curvature estimate, which includes a pointwise curvature bound on a smaller ball \cite{ch10:Bellettini2025}.

\begin{theorem}\label{ch07:theorem:background-bellettini}
For a properly immersed two-sided stable minimal hypersurface in $B_{2R}(0)$ with $0\in M$ and $n\le6$, there is $\epsilon_0(n)>0$ such that
\begin{equation}\label{ch07:equation:intro-bellettini-smallness}
(2R)^{-(n-2)}\int_{M\cap B_{2R}}|A|^2dV_g\le\epsilon_0(n)
\end{equation}
implies a pointwise curvature bound in $B_{R/2}$ \cite{ch10:Bellettini2025}.
\end{theorem}

Bellettini's small-energy condition has the dilation relation
\begin{equation}\label{ch07:equation:organic-background-bellettini-scaling}
M\longmapsto\lambda M,\quad R\longmapsto\lambda R,
\qquad
R^{-(n-2)}\int_{M\cap B_R}|A|^2dV_g\longmapsto
\text{the same quantity},
\end{equation}
where the curvature contributes $\lambda^{-2}$, volume contributes $\lambda^n$, and the prefactor contributes $\lambda^{2-n}$. Consequently, the weighted integral with $q=n-2$ has the same scaling as the small-energy condition.

Minter studied stable varifolds near classical cones of density $5/2$, including higher multiplicity and branching \cite{ch10:Minter2025b}. 
More recent work changes the allowable singular geometry rather than the radial exponent studied here. Carlotto, Li, and Wang proved non-persistence of strongly isolated singularities in their generic setting \cite{ch07:CarlottoLiWang2025}. 
Chodosh, Mantoulidis, Schulze, and Wang treated dimension 11 \cite{ch15:Chodosh2025}. 
Dimler constructed minimal submanifolds with prescribed finite collections of isolated singularities \cite{ch07:Dimler2025}.
Chodosh, Mantoulidis, and Schulze established generic regularity for minimizing hypersurfaces in dimensions 9 and 10 \cite{ch07:ChodoshMantoulidisSchulze2023}. 
Chodosh, Li, Minter, and Stryker proved the corresponding theorem in $\mathbb R^5$ \cite{ch10:ChodoshLiMinterStryker2024}.
Hong, Li, and Wang treated $\mathbb R^7$ in their current preprint \cite{ch05:HongLiWang2026}.
Liu constructed area-minimizing submanifolds with fractal singular sets \cite{ch07:Liu2026}.
To refer to these classifications succinctly, we use the following property.
\begin{definition}\label{ch07:definition:stable-bernstein-property}
We say that $\mathrm{SB}(n)$ holds if every complete, connected, two-sided stable minimal immersion $M^n\to\mathbb R^{n+1}$ is an affine hyperplane.
\end{definition}
Thus, when $\mathrm{SB}(n)$ holds, a complete connected two-sided stable minimal immersion satisfies
\begin{equation}\label{ch07:equation:organic-background-bernstein}
A\equiv0,
\qquad r(M)=a+P
\end{equation}
for an affine hyperplane $P$.

These developments leave a separate normalization problem. For general $p,q$, dilation yields
\begin{equation}\label{ch07:equation:organic-background-three-scalings}
|r|^{-q}\mapsto\lambda^{-q}|r|^{-q},
\qquad |A|^p\mapsto\lambda^{-p}|A|^p,
\qquad dV_g\mapsto\lambda^ndV_g .
\end{equation}
Their product has homogeneity $n-q-p$. We therefore fix the curvature moments and their normalized defects by
\begin{equation}\label{ch07:equation:background-moment-notation}
I_{q,p}(M;R):=\int_{M\cap B_R}|r|^{-q}|A|^pdV_g,
\qquad
E_{\Sigma,p}:=\int_\Sigma|A_\Sigma|^pd\sigma,
\end{equation}
and
\begin{equation}\label{ch07:equation:organic-background-defect}
\mathcal D_{q,p}(M;R):=R^{q+p-n}I_{q,p}(M;R).
\end{equation}
For $0<\delta<R$, the annular and truncated conventions are
\begin{equation}\label{ch07:equation:background-truncated-moment-notation}
I_{q,p}(M;\delta,R):=\int_{M\cap(B_R\setminus B_\delta)}|r|^{-q}|A|^pdV_g.
\end{equation}
When $p=2$, we abbreviate $I_q=I_{q,2}$, $\mathcal D_q=\mathcal D_{q,2}$, and $E_\Sigma=E_{\Sigma,2}$, and the critical weight is $q=n-2$, matching \eqref{ch07:equation:organic-background-bellettini-scaling}. For the original choice $q=2,p=2$, the homogeneity is $n-4$, and hence an unnormalized small integral has a dimension-dependent meaning. The purpose of this paper is to determine how the normalized defect retains link information in all three radial regimes and how that information interacts with the regularity results above.

The development of double-layer cutoff energy and tail criteria for stable Bernstein rigidity in \cite{zeng:ch05} provides a series-level counterpart to the present study of scale-normalized defects and renormalized cone energies. Its role here is to clarify the application background and the division of analytic tasks. Related external foundations include \cite{ch08:Allard1972,ch10:Wick2014}, which supply the variational, geometric, or measure-theoretic inputs used in the subsequent arguments. In this setting, the present chapter renormalizes the cone contribution before applying the weighted integral estimates and the rectifiable-set classification.

\subsection{Motivation and difficulties}\label{ch07:subsection:motivation-difficulties}
For $q=2$ and $n>4$, the radial integral $\int_0^Rt^{n-5}dt$ converges at the vertex. Hence even a nonflat stable cone may have arbitrarily small weighted curvature integral. Normalizing this integral by $R^{4-n}$ leaves a nonzero link-curvature invariant. This observation exposes the difference between a small unnormalized integral and a genuinely small normalized defect.

The critical exponent $q=n-2$ has a different analytic nature. The radial power becomes $-1$, and the relevant invariant is logarithmic rather than polynomial. Any proof of the critical statement must therefore preserve both the lower cutoff and its logarithmic scaling; simply discarding it as an $o(1)$ error would lose the link information.

Finally, an asymptotic argument requires control of the full product
\[
|r|^{-q}|A_M|^2dV_M,
\]
not merely of curvature. We include both the curvature error and the volume error and verify that their product remains of order $O(r^\alpha)$ before integrating.

\subsection{Main results}\label{ch07:subsection:main-results}
In this paper, our main geometric conclusions are critical flat-link finiteness, Allard regularity, and two-ended curvature rigidity. Their proofs are given in Sections~\ref{ch07:section:weighted-choi-schoen-main-theorem} and \ref{ch07:section:dichotomy-weighted-regularity-n-ge7}; the elementary radial computations are postponed to these sections as auxiliary propositions.
\begin{theorem}\label{ch07:theorem:asymptotic-renormalization}
Assume that, near the vertex,
\begin{equation}\label{ch07:equation:main-asymptotic-assumption}
|A_M|^2(r,\omega)=r^{-2}\bigl(|A_\Sigma(\omega)|^2+O(r^\alpha)\bigr),
\qquad dV_M=r^{n-1}(1+O(r^\alpha))dr\,d\sigma
\end{equation}
for some $\alpha>0$. Then, as $R\downarrow0$,
\begin{equation}\label{ch07:equation:main-asymptotic-defect}
\mathcal D_q(M;R)=\frac{E_\Sigma}{n-q-2}+O(R^\alpha)
\quad(q<n-2),
\end{equation}
and, at $q=n-2$,
\begin{equation}\label{ch07:equation:main-critical-limit}
\lim_{\delta\downarrow0}\frac{I_{n-2}(M;\delta,R)}{\log(R/\delta)}=E_\Sigma .
\end{equation}
If $q>n-2$ and $E_\Sigma>0$, then $\mathcal D_q(M;R)\to+\infty$, and the finite lower-cutoff normalization satisfies
\begin{equation}\label{ch07:equation:main-supercritical-recovery}
\lim_{\delta\downarrow0}\delta^{q+2-n}I_q(M;\delta,R)
=\frac{E_\Sigma}{q+2-n}.
\end{equation}
Moreover, $I_{n-2}(M;R)<\infty$ if and only if $E_\Sigma=0$; in the flat-link case it is $O(R^\alpha)$.
\end{theorem}
\begin{remarkstar}
Compared with double-layer cutoff energy and tail criteria for stable Bernstein rigidity \cite{zeng:ch05}, the present chapter renormalizes the cone contribution before applying the weighted integral estimates and the rectifiable-set classification. The comparison separates the roles of the two constructions rather than identifying their constants or hypotheses.
\end{remarkstar}

\begin{remark}
Quadratic-cone perturbation theory describes the hypersurface itself near a minimizing cone \cite{ch07:EdelenSpolaor2023}. The present result instead recovers a scalar link invariant through explicit asymptotic errors, and its critical flat-link finiteness criterion complements that geometric perturbation theory.
\end{remark}

\begin{corollary}\label{ch07:corollary:organic-critical-allard-removability}
Let $V$ be a stationary integral $n$-varifold with density at least one almost everywhere. Suppose that near $0$ its regular part has the conic asymptotics \eqref{ch07:equation:main-asymptotic-assumption} with a connected smooth link and that $I_{n-2}(V;R)<\infty$. Then the model link is a great sphere. If the associated tangent cone has multiplicity one, Allard's mass-ratio hypothesis holds at all sufficiently small scales and $V$ is smoothly embedded near $0$.
\end{corollary}
\begin{remark}
The multiplicity-one hypothesis is essential. A union of several distinct hyperplanes has vanishing second fundamental form on its regular part, but its vertex density is the number of sheets. Thus curvature finiteness detects the flat model, while density controls sheet multiplicity and completes the regularity conclusion.
\end{remark}

\begin{theorem}\label{ch07:theorem:two-ended-global-moment}
For every nonflat exact cone and every $p,q>0$, the global integral $I_{q,p}(C;\infty)$ diverges. Near infinity it converges only when $q>n-p$, while near the vertex it converges only when $q<n-p$.
\end{theorem}
\begin{remarkstar}
The framework of weighted integral estimates for stable minimal hypersurfaces \cite{zeng:ch06} complements scale-normalized defects and renormalized cone energies: the former supplies its own geometric or variational input, while the present argument uses that input only at the level of background and method comparison.
\end{remarkstar}

\begin{remark}
The endpoint conditions are complementary: vertex finiteness requires $q<n-p$, whereas tail finiteness requires $q>n-p$. This two-ended rigidity is distinct from stable Bernstein flatness, since nonflat stable cones exist in high dimensions even though their global weighted curvature cannot be finite at both ends.
\end{remark}

\begin{corollary}\label{ch07:corollary:two-model-weights}
Assume the conic asymptotics \eqref{ch07:equation:main-asymptotic-assumption}. For $n>4$, we have
\begin{equation}\label{ch07:equation:main-q2-limit}
\lim_{R\downarrow0}R^{4-n}\int_{M\cap B_R}|r|^{-2}|A|^2dV_g
=\frac{E_\Sigma}{n-4},
\end{equation}
whereas the unnormalized integral tends to zero when $E_\Sigma$ is finite. At $q=n-2$, finiteness of $I_{n-2}$ forces $E_\Sigma=0$.
\end{corollary}
\begin{remark}
The first identity recovers the link energy at a fixed scale and is distinct from Bellettini's small-energy curvature estimate. The two model weights thus separate the dimensional loss of the unnormalized integral from the flat-link alternative at the critical exponent.
\end{remark}

\subsection{Organization of the paper}\label{ch07:subsection:organization}
We begin in Section~\ref{ch07:section:preliminaries-notation} by fixing the geometric notation and deriving the radial and spectral identities. The normalized moments are then analyzed in Section~\ref{ch07:section:weighted-choi-schoen-main-theorem}, where we establish the weighted regularity comparison, critical flat-link finiteness, and supercritical renormalization. Section~\ref{ch07:section:dichotomy-weighted-regularity-n-ge7} treats conical singularities, tangent-cone alternatives, and explicit Clifford models. As some applications, we develop the low-dimensional global consequences in Section~\ref{ch07:section:global-rigidity-low-dimension-stable-minimal-hypersurfaces}, while Section~\ref{ch07:section:weighted-singularity-varifolds-harmonic-maps} formulates the varifold and harmonic-map criteria. The final section establishes the global $L^p$ criteria and the properness results.

\section{Preliminaries and Notation}\label{ch07:section:preliminaries-notation}
At the outset, we fix the metric, variational, and radial conventions used throughout the subsequent calculations.

\subsection{Geometric setup}\label{ch07:subsection:geometric-setup}
Throughout this paper, $M^n$ denotes a smooth $n$-dimensional manifold and $r:M\to\mathbb{R}^{n+1}$ a smooth immersion. The pullback metric $g=r^*\delta_{\mathbb{R}^{n+1}}$ makes $(M,g)$ a Riemannian manifold. The Levi-Civita connection of $(M,g)$ is denoted by $\nabla_g$, and the Laplace--Beltrami operator by $\Delta_g=\operatorname{div}_g\nabla_g$. The Riemannian volume form is $dV_g$, and the intrinsic distance is $d_g(\cdot,\cdot)$.
For $x\in M$, the differential $dr_x:T_xM\to\mathbb{R}^{n+1}$ is injective. The tangent space $T_xM$ is identified with its image $dr_x(T_xM)\subset\mathbb{R}^{n+1}$, an $n$-dimensional subspace. The unit normal $\nu(x)\in\mathbb{R}^{n+1}$ satisfies $\langle\nu(x),dr_x(T_xM)\rangle=0$ and $|\nu(x)|=1$. The second fundamental form $A_x:T_xM\times T_xM\to\mathbb{R}$ is
\begin{equation}\label{ch07:equation:prelim-a-def}
A_x(X,Y)=\langle\nabla_X^{\mathbb{R}^{n+1}}\nu,Y\rangle_{\mathbb{R}^{n+1}}
=-\langle\nu,\nabla_X^{\mathbb{R}^{n+1}}Y\rangle_{\mathbb{R}^{n+1}},
\end{equation}
where $X,Y$ are extended to local tangent vector fields. In a local orthonormal frame $\{e_i\}_{i=1}^n$, we write $A_{ij}=A(e_i,e_j)$ and $|A|_g^2=\sum_{i,j=1}^n A_{ij}^2$. The mean curvature is $H=g^{ij}A_{ij}=\sum_{i=1}^n A_{ii}$. The immersion is minimal if $H\equiv 0$.
We recall that the Gauss equation relates the intrinsic curvature of $(M,g)$ to the second fundamental form:
\begin{equation}\label{ch07:equation:prelim-gauss}
R_{ijkl}=A_{ik}A_{jl}-A_{il}A_{jk},
\end{equation}
where $R_{ijkl}$ is the $(0,4)$ Riemann curvature tensor of $(M,g)$. Contracting yields the Ricci tensor
\begin{equation}\label{ch07:equation:prelim-ricci}
\operatorname{Ric}_{ij}=R^k{}_{ikj}=-A_{ik}A_{kj},
\end{equation}
and the scalar curvature $R=g^{ij}\operatorname{Ric}_{ij}=-|A|_g^2$. In particular, a minimal hypersurface in Euclidean space has non-positive Ricci curvature and non-positive scalar curvature.
Moreover, the Codazzi equation states that the covariant derivative of $A$ is totally symmetric:
\begin{equation}\label{ch07:equation:prelim-codazzi}
\nabla_i A_{jk}=\nabla_j A_{ik}=\nabla_k A_{ij}.
\end{equation}
This identity is essential for the Simons calculation presented below.

\subsection{The Jacobi operator and stability}\label{ch07:subsection:jacobi-operator-stability}
The second variation of area for a minimal hypersurface in the direction of a normal variation $\varphi\nu$ ($\varphi\in C_0^\infty(M)$) is
\begin{equation}\label{ch07:equation:prelim-second-variation}
\frac{d^2}{dt^2}\operatorname{Area}(M_t)\bigg|_{t=0}
=\int_M\bigl(|\nabla_g\varphi|_g^2-|A|_g^2\varphi^2\bigr)\,dV_g
=\int_M\varphi\,L_g\varphi\,dV_g,
\end{equation}
where $L_g=-\Delta_g-|A|_g^2$ is the nonnegative stability operator. Integration by parts yields
$\int_M\varphi L_g\varphi\,dV_g=\int_M(|\nabla_g\varphi|_g^2-|A|_g^2\varphi^2)\,dV_g$. The minimal hypersurface is stable if the second variation is nonnegative for all compactly supported variations, i.e.,
\begin{equation}\label{ch07:equation:prelim-stability}
\int_M\bigl(|\nabla_g\varphi|_g^2-|A|_g^2\varphi^2\bigr)\,dV_g\ge 0,
\qquad\forall\varphi\in C_0^\infty(M).
\end{equation}
The operator $L_g=-\Delta_g-|A|_g^2$ is formally self-adjoint on $L^2(M,dV_g)$. Stability means nonnegativity of its quadratic form, or equivalently nonnegative bottom of spectrum on every compact subdomain. We use two-sided stable immersions throughout; embeddedness or properness is added only when explicitly stated.

\subsection{Radial weight and scaling}\label{ch07:subsection:radial-weight-scaling}
Throughout the paper, we write $M_*:=M\setminus r^{-1}(0)$ whenever a radial weight is involved. The radial weight function $w:M_*\to\mathbb{R}_{>0}$ is defined by $w(x)=|r(x)|_{\mathbb{R}^{n+1}}^2$. Since $r$ is a minimal immersion, each coordinate function $r^\alpha$ satisfies $\Delta_g r^\alpha=0$, and hence
\begin{equation}\label{ch07:equation:prelim-delta-w}
\Delta_g w=\Delta_g(|r|^2)=2\sum_{\alpha=1}^{n+1}|\nabla_g r^\alpha|_g^2+2\sum_{\alpha=1}^{n+1}r^\alpha\Delta_g r^\alpha=2n,
\end{equation}
where we used $\sum_\alpha|\nabla_g r^\alpha|_g^2=n$ (since $r$ is an isometric immersion). The gradient of $w$ satisfies
\begin{equation}\label{ch07:equation:prelim-grad-w}
\nabla_g w=2r^T,\qquad |\nabla_g w|_g^2=4|r^T|^2\le 4w,
\end{equation}
where $r^T$ is the tangential component of the position vector, i.e., $r^T=r-\langle r,\nu\rangle\nu$. In general, $|r^T|^2=w-\langle r,\nu\rangle^2\le w$, with equality if and only if the position vector is tangent to $M$ at $x$.
Differentiating \eqref{ch07:equation:prelim-grad-w} and using the Weingarten equation give
\begin{equation}\label{ch07:equation:prelim-hess-w}
\nabla_g^2 w(X,Y)=2\langle X,Y\rangle-2A(X,Y)\langle r,\nu\rangle.
\end{equation}
This identity is used in the weighted integral calculations below. Under the scaling $r_{\sigma_e}=\sigma_e^{-1}r$, $g_{\sigma_e}=\sigma_e^{-2}g$, the geometric quantities transform as
\begin{equation}\label{ch07:equation:prelim-scaling}
|A_{g_{\sigma_e}}|_{g_{\sigma_e}}=\sigma_e|A|_g,\quad
dV_{g_{\sigma_e}}=\sigma_e^{-n}dV_g,\quad
w_{\sigma_e}=\sigma_e^{-2}w,\quad
H_{\sigma_e}=\sigma_e H.
\end{equation}
Minimality and stability are invariant under scaling.

\subsection{Integral identities}\label{ch07:subsection:integral-identities}
For a smooth function $f$ on $M$ and a compactly supported vector field $X$, the divergence theorem yields
\begin{equation}\label{ch07:equation:prelim-divergence}
\int_M\operatorname{div}_g X\,dV_g=0.
\end{equation}
As a consequence, for $X=f\nabla_g u$, this yields the integration-by-parts formula
\begin{equation}\label{ch07:equation:prelim-ibp}
\int_M f\Delta_g u\,dV_g=-\int_M\langle\nabla_g f,\nabla_g u\rangle_g\,dV_g.
\end{equation}
In addition, for a harmonic function $u$ ($\Delta_g u=0$) and an ambient cutoff $\zeta_R$ such that $\zeta_R\circ r$ has compact support on $M$ (in particular, when $r$ is proper), the divergence theorem yields
\begin{equation}\label{ch07:equation:prelim-harmonic-div}
\int_M\operatorname{div}_g\bigl(u(\zeta_R\circ r)\nabla_g u\bigr)\,dV_g=0.
\end{equation}
We also remark that the Hardy estimate is a consequence of minimality rather than of a polar-coordinate assumption on $M$. To display the precise place where the exponent is selected, let $a>0$ and consider
\[
X_a=\varphi^2w^{-a}r^T,
\qquad \varphi\in C_c^\infty(M_*).
\]
Since $\nabla_gw=2r^T$, direct differentiation yields
\begin{equation}\label{ch07:equation:organic-hardy-general-divergence}
\begin{aligned}
\operatorname{div}_gX_a
={}&2\varphi w^{-a}\langle\nabla_g\varphi,r^T\rangle_g
+n\varphi^2w^{-a}
-2a\varphi^2w^{-a-1}|r^T|^2 .
\end{aligned}
\end{equation}
No curvature hypothesis is used in this algebraic identity. The factor $n$ is exactly $\operatorname{div}_g(r^T)=\frac12\Delta_gw$, and the last term contains $|r^T|^2$, not $w$.

\begin{lemma}\label{ch07:lemma:organic-euclidean-hardy-identity}
Let $\rho=|x|$ and let $\varphi\in C_c^\infty(\mathbb R^n\setminus\{0\})$. If $u=\rho^{-1}\varphi$, then
\begin{equation}\label{ch07:equation:organic-euclidean-hardy-identity}
\int_{\mathbb R^n}\rho^{-2}|\nabla\varphi|^2dx
=\int_{\mathbb R^n}|\nabla u|^2dx
-(n-3)\int_{\mathbb R^n}\rho^{-2}u^2dx .
\end{equation}
Consequently, for $n>4$, we have
\begin{equation}\label{ch07:equation:organic-euclidean-hardy-sharp}
\int_{\mathbb R^n}\rho^{-2}|\nabla\varphi|^2dx
\ge \frac{(n-4)^2}{4}\int_{\mathbb R^n}\rho^{-4}\varphi^2dx ,
\end{equation}
and $(n-4)^2/4$ is the largest constant independent of $\varphi$.
\end{lemma}
\begin{proof}
From $\varphi=\rho u$, we obtain
\[
\nabla\varphi=u\nabla\rho+\rho\nabla u,
\qquad |\nabla\rho|=1,
\qquad \langle\nabla\rho,\nabla u\rangle=\partial_\rho u .
\]
Therefore, multiplication by $\rho^{-2}$ yields
\begin{equation}\label{ch07:equation:organic-euclidean-pointwise-expansion}
\rho^{-2}|\nabla\varphi|^2
=\rho^{-2}u^2+2\rho^{-1}u\partial_\rho u+|\nabla u|^2 .
\end{equation}
Write $dx=\rho^{n-1}d\rho\,d\omega$. For each fixed $\omega$, compact support away from the origin and infinity yields
\begin{equation}\label{ch07:equation:organic-euclidean-cross-radial}
\begin{aligned}
\int_0^\infty 2u\partial_\rho u\,\rho^{n-2}d\rho
&=\int_0^\infty \partial_\rho(u^2)\rho^{n-2}d\rho\\
&=\left[u^2\rho^{n-2}\right]_0^\infty
-(n-2)\int_0^\infty u^2\rho^{n-3}d\rho\\
&=-(n-2)\int_0^\infty u^2\rho^{n-3}d\rho .
\end{aligned}
\end{equation}
Adding the first term $\int u^2\rho^{n-3}d\rho$ leaves the coefficient $-(n-3)$. Integration over $S^{n-1}$ proves \eqref{ch07:equation:organic-euclidean-hardy-identity}.
The ordinary sharp Hardy inequality in $\mathbb R^n$ is
\begin{equation}\label{ch07:equation:organic-ordinary-hardy}
\int_{\mathbb R^n}|\nabla u|^2dx
\ge\frac{(n-2)^2}{4}\int_{\mathbb R^n}\rho^{-2}u^2dx .
\end{equation}
Substitution into \eqref{ch07:equation:organic-euclidean-hardy-identity} yields the constant
\[
\frac{(n-2)^2}{4}-(n-3)
=\frac{n^2-4n+4-4n+12}{4}
=\frac{(n-4)^2}{4}.
\]
Since $\varphi=\rho u$, the right-hand side is precisely $\int\rho^{-4}\varphi^2dx$.
To verify optimality, choose a nonzero radial $f\in C_c^\infty(\mathbb R^n\setminus\{0\})$ for which the ordinary Hardy quotient is arbitrarily close to $(n-2)^2/4$; logarithmic radial truncations of $\rho^{-(n-2)/2}$ provide such a sequence after the usual cutoff error calculation. Putting $\varphi=\rho u$ in \eqref{ch07:equation:organic-euclidean-hardy-identity} shows that the weighted quotient has the same infimum after subtracting $n-3$. Hence no larger constant can hold for every $\varphi$.
\end{proof}

\begin{proposition}\label{ch07:lemma:organic-minimal-hardy-complete}
For a minimal immersion $M^n\to\mathbb R^{n+1}$ with $n>4$ and $\varphi\in C_c^\infty(M_*)$,
\begin{equation}\label{ch07:equation:organic-minimal-hardy-complete}
\int_Mw^{-1}|\nabla_g\varphi|_g^2dV_g
\ge\frac{(n-4)^2}{4}\int_Mw^{-2}\varphi^2dV_g .
\end{equation}
\end{proposition}
\begin{proof}
Take $a=2$ in \eqref{ch07:equation:organic-hardy-general-divergence} and integrate. With
\[
I=\int_Mw^{-1}|\nabla_g\varphi|^2dV_g,\qquad
A=\int_Mw^{-2}\varphi^2dV_g,\qquad
B=\int_Mw^{-3}|r^T|^2\varphi^2dV_g,
\]
the divergence theorem yields $nA-4B=-2J$, where
\[
J=\int_M\varphi w^{-2}\langle\nabla_g\varphi,r^T\rangle_gdV_g .
\]
The pointwise bound $|r^T|^2\le w$ yields $0\le B\le A$. Therefore, we derive
\begin{equation}\label{ch07:equation:organic-minimal-hardy-left}
(n-4)A=nA-4A\le nA-4B=-2J .
\end{equation}
On the other hand, Cauchy--Schwarz applies with the two exact weights
\[
|\varphi|w^{-2}|\nabla_g\varphi||r^T|
=\bigl(w^{-1/2}|\nabla_g\varphi|\bigr)
\bigl(|\varphi|w^{-3/2}|r^T|\bigr),
\]
and hence we obtain
\begin{equation}\label{ch07:equation:organic-minimal-hardy-cross}
|J|\le I^{1/2}B^{1/2}\le I^{1/2}A^{1/2}.
\end{equation}
Thus $(n-4)A\le2I^{1/2}A^{1/2}$. If $A>0$, divide by $A^{1/2}$ and square; if $A=0$, then $\varphi$ vanishes identically. This proves \eqref{ch07:equation:organic-minimal-hardy-complete} without identifying $|r^T|^2$ with $w$.
\end{proof}

The calculation also explains why the vector field $\varphi^2w^{-1}r^T$ does not prove the same estimate. At $a=1$, Cauchy--Schwarz produces the moment $\int w^{-1}|r^T|^2\varphi^2$, which is not controlled by $\int w^{-2}\varphi^2$ in the direction required by the argument. Choosing $a=2$ is therefore not a cosmetic change: it makes the two Cauchy--Schwarz factors exactly $I$ and $B$.

\begin{corollary}\label{ch07:corollary:organic-hardy-radial-equality}
On $\mathbb R^n\setminus\{0\}$, equality in \eqref{ch07:equation:organic-euclidean-hardy-sharp} is characterized, through $u=\rho^{-1}\varphi$, by equality in the ordinary Hardy inequality. In particular, there is no nonzero compactly supported smooth equality case; the equality sequence approaches the radial profile $u=\rho^{-(n-2)/2}$, equivalently $\varphi=\rho^{(4-n)/2}$, away from the two cutoffs.
\end{corollary}
\begin{proof}
Every inequality in the proof of Lemma~\ref{ch07:lemma:organic-euclidean-hardy-identity} is an identity except for the application of ordinary Hardy's inequality. Thus equality in the weighted estimate is equivalent to equality in \eqref{ch07:equation:organic-ordinary-hardy}. The classical Hardy quotient has no compactly supported smooth minimizer: if $\int|\nabla u|^2$ and $\int\rho^{-2}u^2$ are finite, equality forces the nonnegative remainder in the standard ground-state factorization to vanish, hence $u$ is radially proportional to $\rho^{-(n-2)/2}$ on each connected component of its support. Such a function cannot be a nonzero element of $C_c^\infty(\mathbb R^n\setminus\{0\})$. The relation $\varphi=\rho u$ yields the second profile.
\end{proof}

\medskip
Let $\varphi\in C_c^\infty(B_2\setminus B_1)$ be nonzero and put $\varphi_\lambda(x)=\varphi(\lambda x)$. Since $\operatorname{supp}\varphi_\lambda\subset B_{2/\lambda}\setminus B_{1/\lambda}$, changing variables $y=\lambda x$ yields
\begin{equation}\label{ch07:equation:organic-bad-hardy-scaling-i}
\begin{aligned}
\int \lvert x\rvert^{-2}|\nabla\varphi_\lambda(x)|^2dx
&=\lambda^2\int |x|^{-2}|\nabla\varphi|^2(\lambda x)dx\\
&=\lambda^{4-n}\int |y|^{-2}|\nabla\varphi(y)|^2dy ,
\end{aligned}
\end{equation}
whereas
\begin{equation}\label{ch07:equation:organic-bad-hardy-scaling-j}
\int |x|^{-6}\varphi_\lambda(x)^2dx
=\lambda^{6-n}\int |y|^{-6}\varphi(y)^2dy .
\end{equation}
If a universal positive constant $C$ related these two quantities by $I(\varphi_\lambda)\ge C J(\varphi_\lambda)$, then we conclude that
\[
0<C\le \lambda^{-2}\frac{I(\varphi)}{J(\varphi)}\longrightarrow0
\qquad(\lambda\to\infty),
\]
which is a contradiction. Therefore, this test leaves the correct target $\int w^{-2}\varphi^2=\int|x|^{-4}\varphi^2$ unaffected: that term scales as $\lambda^{4-n}$, exactly like the weighted Dirichlet integral.

For completeness, the local $n=2$ statement used elsewhere in the paper is only a domain-dependent Dirichlet--Poincar\'e inequality. If $\Omega\subset\subset M_*$ and $w^{-1}$ has positive upper and lower bounds on $\Omega$, then
\begin{equation}\label{ch07:equation:organic-n2-domain-poincare}
\lambda_1(\Omega,w^{-1}dV_g)
=\inf_{\varphi\in C_c^\infty(\Omega)\setminus\{0\}}
\frac{\int_\Omega w^{-1}|\nabla_g\varphi|^2dV_g}
{\int_\Omega w^{-2}\varphi^2dV_g}>0 .
\end{equation}
Indeed, the denominator is bounded by $(\inf_\Omega w)^{-2}\int_\Omega\varphi^2dV_g$, while the numerator is bounded below by $(\sup_\Omega w)^{-1}\int_\Omega|\nabla_g\varphi|^2dV_g$. The ordinary Dirichlet first eigenvalue is positive by Rellich compactness. The constant in \eqref{ch07:equation:organic-n2-domain-poincare} therefore depends on $\Omega$ and on the bounds of $w$ on $\Omega$.

\subsection{Minimal cones and the Simons cone}\label{ch07:subsection:minimal-cones-simons}
A minimal cone $C\subset\mathbb{R}^{n+1}$ is a minimal hypersurface invariant under radial dilations: $x\in C\Rightarrow tx\in C$ for all $t>0$. Its link $\Sigma=C\cap S^n$ is a minimal hypersurface in the unit sphere $S^n$. The second fundamental form of the cone satisfies
\begin{equation}\label{ch07:equation:prelim-cone-curvature}
|A_C|(t\omega)=\frac{1}{t}|A_\Sigma|(\omega),\qquad t>0,\ \omega\in\Sigma,
\end{equation}
and the volume element is $dV_C=t^{n-1}dt\,d\mathcal{H}^{n-1}_\Sigma$.

The Simons cone $C_{2m}\subset\mathbb{R}^{2m}$ ($m\ge 4$) is defined by $\sum_{i=1}^m x_i^2=\sum_{i=m+1}^{2m}x_i^2$. Its link is $S^{m-1}(1/\sqrt{2})\times S^{m-1}(1/\sqrt{2})\subset S^{2m-1}$, which is minimal. The Simons cone is area-minimizing for $m\ge 4$ \cite{ch07:Davini2004}, and it provides the key example explaining the dimensional threshold at $n=7$.

For $2\le n\le 6$, every stable minimal cone with smooth link is an affine hyperplane \cite{ch08:Simons1968}. This classification is the foundation for the bi-Lipschitz distance equivalence and the low-dimensional regularity theory.

\begin{definition}\label{ch07:definition:isolated-conical-singularity}
Every expression containing $w^{-1}$ or $w(y)^{-1}|A|^2(y)$ is restricted to the punctured domain $M_*$ introduced above. An isolated conical singularity is treated through a stationary integral varifold $V$ whose regular part is smooth away from $0$, whose metric completion adds the vertex $0$, and which has a tangent cone at $0$. The metric completion and the varifold closure supply the density and mass ratios at the vertex, with respect to $\|V\|$.
\end{definition}

The stable Bernstein property $\mathrm{SB}(n)$ is exactly Definition~\ref{ch07:definition:stable-bernstein-property}; the classifications used in this paper are recalled in the following remark.
\begin{remark}\label{ch07:remark:stable-bernstein-sources}
The case $n=2$ was proved by do Carmo--Peng \cite{ch07:dCP1979} and independently by Fischer-Colbrie--Schoen \cite{ch07:FischerColbrieSchoen1980}. The cases $n=3$ and $n=4$ are established in \cite{ch10:ChodoshLi2024} and \cite{ch10:ChodoshLiMinterStryker2024}, respectively, while the cases $n=5,6$ are established in the preprints \cite{ch05:Mazet2025,ch05:HongLiWang2026}.
\end{remark}
\medskip
For a constant vector $a\in\mathbb R^{n+1}$, the translation $r_t=r+ta$ has normal speed $\langle a,\nu\rangle$. Since every member of this family is minimal, differentiating the minimality equation at $t=0$ yields
\begin{equation}\label{ch07:equation:jacobi-translation-detailed}
(-\Delta_g-|A|^2)\langle a,\nu\rangle=0.
\end{equation}
For the dilation $r_t=(1+t)r$, the normal speed is $\langle r,\nu\rangle$, and hence
\begin{equation}\label{ch07:equation:jacobi-dilation-detailed}
(-\Delta_g-|A|^2)\langle r,\nu\rangle=0.
\end{equation}
The second identity is generated by scaling, not by translation. Direct differentiation also yields
\begin{equation}\label{ch07:equation:radial-hessian-detailed}
\nabla_g^2w(X,Y)=2\langle X,Y\rangle-2A(X,Y)\langle r,\nu\rangle.
\end{equation}
Indeed, differentiating $\nabla_gw=2r^T$ yields the tangential term $2g$ and the normal term $-2A\langle r,\nu\rangle$.

If $u>0$ satisfies $(-\Delta_g-|A|^2)u=0$ and $\psi=uv$ is compactly supported, then
\begin{equation}\label{ch07:equation:positive-jacobi-ground-state-detailed}
\begin{aligned}
Q(\psi)
&=\int_M\left(u^2|\nabla v|^2+2uv\langle\nabla u,\nabla v\rangle
+v^2|\nabla u|^2-|A|^2u^2v^2\right)dV_g\\
&=\int_Mu^2|\nabla v|^2dV_g
-\int_Muv^2(\Delta_gu+|A|^2u)dV_g\\
&=\int_Mu^2|\nabla v|^2dV_g\ge0.
\end{aligned}
\end{equation}
This is the ground-state form of the stability criterion.
\medskip
For a stationary integral $n$-varifold $V$ in $\mathbb R^{n+1}$, define
\begin{equation}\label{ch07:equation:monotonicity-ratio-detailed}
\Theta(V,x,r)=\frac{\|V\|(B_r(x))}{\omega_n r^n}.
\end{equation}
The stationary monotonicity formula states that $\Theta(V,x,r)$ is nondecreasing in $r$ \cite{ch08:Allard1972}. Its proof uses compactly supported radial cutoffs. In particular, the density
\begin{equation}\label{ch07:equation:density-limit-detailed}
\Theta(V,x)=\lim_{r\downarrow0}\Theta(V,x,r)
\end{equation}
exists. A smooth multiplicity-one point has density one, whereas a nonflat cone has density determined by the normalized volume of its link.

Allard's regularity theorem is used below only in this density-one regime \cite{ch08:Allard1972}: if the mass-ratio hypothesis \eqref{ch07:equation:intro-allard-mass-ratio} holds for some $\rho>0$,
then $V$ is smooth and embedded in a neighborhood of $x$. A nonflat Simons cone cannot satisfy this condition because its density exceeds one.
\medskip
On $\mathbb R^n$, take a nonzero $\varphi$ supported in $B_2\setminus B_1$ and set $\varphi_\lambda(x)=\varphi(\lambda x)$. Then
\begin{equation}\label{ch07:equation:poincare-scaling-left-detailed}
\int w^{-1}|\nabla\varphi_\lambda|^2dx
=\lambda^{4-n}I(\varphi),
\qquad
\int w^{-3}\varphi_\lambda^2dx
=\lambda^{6-n}J(\varphi).
\end{equation}
A uniform inequality between these quantities would imply
\begin{equation}\label{ch07:equation:poincare-scaling-contradiction-detailed}
0<C(n)\le\lambda^{-2}\frac{I(\varphi)}{J(\varphi)}\longrightarrow0
\qquad(\lambda\to\infty).
\end{equation}
The scaling identity selects the target weight $w^{-2}$. For $n>4$, the minimal-immersion estimate is
\begin{equation}\label{ch07:equation:weighted-hardy-correct-detailed}
\int_Mw^{-1}|\nabla_g\varphi|^2dV_g
\ge\frac{(n-4)^2}{4}\int_Mw^{-2}\varphi^2dV_g.
\end{equation}
The proof uses $\varphi^2w^{-2}r^T$ in the divergence theorem and the identity $\operatorname{div}_g(r^T)=n$.
\medskip
The principal notation is fixed as follows:
\begin{itemize}
\item $w=|r|^2$, $w_q=|r|^q$, and $M_*=M\setminus r^{-1}(0)$.
\item $I_{q,p}(M;R)=\int_{M\cap B_R}|r|^{-q}|A|^p dV_g$ and $\mathcal D_{q,p}=R^{q+p-n}I_{q,p}$.
\item $E_{\Sigma,p}=\int_\Sigma|A_\Sigma|^p d\sigma$ and $E_\Sigma=E_{\Sigma,2}$.
\item $\mu_1=\mu_1(-\Delta_\Sigma-|A_\Sigma|^2)$, with stability threshold $-(n-2)^2/4$.
\item The critical relation for normalized moments is $q=n-p$; for $p=2$ it becomes $q=n-2$.
\end{itemize}
These conventions make the normalized moments and all subsequent exponents consistent.

The Jacobi fields generated by translations and dilations are given by \eqref{ch07:equation:jacobi-translation-detailed} and \eqref{ch07:equation:jacobi-dilation-detailed}, respectively. In addition, the ground-state identity \eqref{ch07:equation:positive-jacobi-ground-state-detailed} shows that a positive Jacobi function yields stability; these two inputs play different roles in the subsequent calculations.

\medskip

For a stationary integral $n$-varifold, the mass ratio \eqref{ch07:equation:monotonicity-ratio-detailed} is nondecreasing by the monotonicity formula \cite{ch08:Allard1972}. Consequently, the density \eqref{ch07:equation:density-limit-detailed} exists; it equals one at a smooth multiplicity-one point and is larger for a nonflat cone.

\medskip

The curvature Caccioppoli estimate is used only with its precise stability and dimensional hypotheses:
\begin{equation}\label{ch07:equation:curvature-caccioppoli-input}
\int_M\eta^2(|A|^4+|\nabla A|^2)dV_g
\le C\int_M|A|^2|\nabla\eta|^2dV_g.
\end{equation}
In the regimes covered by Schoen--Simon--Yau and Bellettini, it follows from an improved Kato inequality. The ordinary Kato inequality alone does not prove this estimate \cite{ch08:SchoenSimonYau1975,ch10:Bellettini2025}.

\medskip

For a minimal hypersurface $M\subset\mathbb{R}^{n+1}$, the Michael--Simon Sobolev inequality states that for any $f\in C_0^\infty(M)$,
\begin{equation}\label{ch07:equation:michael-simon}
\left(\int_M|f|^{n/(n-1)}\,dV_g\right)^{(n-1)/n}
\le C(n)\int_M\bigl(|\nabla_g f|_g+|H||f|\bigr)\,dV_g.
\end{equation}
Since $H=0$ for a minimal hypersurface, this simplifies to
\begin{equation}\label{ch07:equation:michael-simon-minimal}
\|f\|_{L^{n/(n-1)}(M)}\le C(n)\|\nabla_g f\|_{L^1(M)}.
\end{equation}
The Michael--Simon inequality is used to derive volume growth estimates and mean value inequalities on minimal hypersurfaces.

\medskip

Assume $\mathrm{SB}(n)$. Then $M$ is an affine hyperplane. If it passes through the origin, then
\[
\mathcal H^n(M\cap B_R(0))=\omega_nR^n .
\]
More generally, in nearest-point coordinates its distance $d\ge0$ from the ambient origin yields $|r(x)|^2=|x|^2+d^2$.

\medskip

For $n>4$, Proposition~\ref{ch07:lemma:organic-minimal-hardy-complete} records the sharp consequence of the radial vector-field computation. Its proof uses precisely the divergence identity \eqref{ch07:equation:organic-hardy-general-divergence} with $a=2$, followed by the weighted Cauchy--Schwarz estimate \eqref{ch07:equation:organic-minimal-hardy-cross}.

The radial Hessian has already been computed in \eqref{ch07:equation:prelim-hess-w}. Accordingly, every stress-energy calculation using $\nabla^2w$ must retain the support-function term; the Hessian does not reduce to its ambient Euclidean form on an arbitrary hypersurface.

Codazzi's equation and Ricci commutation yield
\begin{equation}\label{ch07:equation:simons-tensor-prelim}
\Delta_gA_{ij}=\nabla_i\nabla_jH+H(A^2)_{ij}-|A|^2A_{ij}.
\end{equation}
The two curvature contractions are $H(A^2)_{ij}-(A^3)_{ij}$ and $(A^3)_{ij}-|A|^2A_{ij}$. For $H=0$, contraction with $A$ yields $\frac12\Delta|A|^2=|\nabla A|^2-|A|^4$.

\medskip

Let $u=|A|^2$. Simons' identity yields $\Delta_gu\ge-2u^2$. On a ball $B_R^g(x_0)$ where $u\le\Lambda$, this becomes the linear inequality
\begin{equation}\label{ch07:equation:moser-linearized-valid}
\Delta_gu\ge-2\Lambda u .
\end{equation}
The mean-value form of Moser iteration for \eqref{ch07:equation:moser-linearized-valid} is
\begin{equation}\label{ch07:equation:moser-lq}
\sup_{B_{R/2}^g(x_0)}u
\le C\left(\frac1{\mathcal H^n(B_R^g(x_0))}
\int_{B_R^g(x_0)}u^q\,dV_g\right)^{1/q},
\qquad q>0,
\end{equation}
where $C$ depends on $n$, $q$, $\Lambda R^2$, and the local Sobolev geometry. In particular, the case $q=1$ yields
\begin{equation}\label{ch07:equation:moser-final}
\sup_{B_{R/2}^g(x_0)}u
\le\frac{C(n,\Lambda R^2,\text{local geometry})}{\mathcal H^n(B_R^g(x_0))}
\int_{B_R^g(x_0)}u\,dV_g .
\end{equation}
The pointwise bound $u\le\Lambda$ is used to pass from Simons' nonlinear inequality to \eqref{ch07:equation:moser-linearized-valid}. The subsequent argument combines this linearized estimate with a separate Caccioppoli inequality.

If a Caccioppoli estimate is available on $B_{2R}^g(x_0)$ in the form
\begin{equation}\label{ch07:equation:moser-caccioppoli}
\int_{B_R^g(x_0)}u^2dV_g
\le \frac{C_C}{R^2}\int_{B_{2R}^g(x_0)}u\,dV_g,
\end{equation}
then \eqref{ch07:equation:moser-lq} with $q=2$ yields the equivalent normalized statement
\begin{equation}\label{ch07:equation:moser-caccioppoli-mean-value}
\sup_{B_{R/2}^g(x_0)}u
\le C\left(\frac{C_C}{R^2\mathcal H^n(B_R^g(x_0))}
\int_{B_{2R}^g(x_0)}u\,dV_g\right)^{1/2},
\end{equation}
with $C$ depending on $n$, $\Lambda R^2$, and the local Sobolev geometry. The outer ball $B_{2R}^g(x_0)$ contains both integration domains used in these estimates. The constant $C_C$ is the stability- and improved-Kato-dependent constant from the curvature Caccioppoli inequality \cite{ch08:SchoenSimonYau1975,ch10:Bellettini2025}.

For the radial weight, the correct comparison is annular. If $E_R=M\cap(B_R\setminus B_{R/2})$, then $R^2/4\le w\le R^2$ on $E_R$, and hence
\begin{equation}\label{ch07:equation:moser-weighted}
\int_{E_R}|A|^2dV_g
\le4R^2\int_{E_R}w^{-1}|A|^2dV_g,
\qquad
\int_{E_R}w^{-1}|A|^2dV_g
\le4R^{-2}\int_{E_R}|A|^2dV_g .
\end{equation}
Indeed, the first inequality follows from $w^{-1}\ge R^{-2}$, while the second follows from $w^{-1}\le4R^{-2}$. These two estimates relate the weighted and unweighted annular curvature integrals without imposing a pointwise curvature decay rate.

\medskip

If $\Delta_gu\ge-\lambda u$ on $B_R^g(x_0)$, Moser iteration with the Michael--Simon inequality yields $u(x_0)\le C|B_R|^{-1}\int_{B_R}u$. The constant $C$ depends on $n$, $\lambda R^2$, and the local Sobolev geometry.

\medskip

The Michael--Simon inequality is used as an external analytic input \cite{ch08:MichaelSimon1973,ch07:Brendle2021}. Its role is to provide a Sobolev constant for the mean-value estimate.

The Caccioppoli input \eqref{ch07:equation:curvature-caccioppoli-input} requires the improved-Kato and stability hypotheses \cite{ch08:SchoenSimonYau1975,ch10:Bellettini2025}; ordinary Kato gives only $|\nabla|A||\le|\nabla A|$. Likewise, the mean-value estimate \eqref{ch07:equation:moser-final} retains its dependence on $n$, $\lambda R^2$, and the local Sobolev geometry. Such dependence cannot in general be removed: a unit intrinsic ball on a minimal hypersurface need not have a uniform Euclidean lower volume bound, and its Ricci curvature need not be bounded below.

The vector field in \eqref{ch07:equation:organic-hardy-general-divergence} is defined on every minimal immersion without a polar coordinate system. For $n>4$ it yields Proposition~\ref{ch07:lemma:organic-minimal-hardy-complete}; for $n=2$ we use only the domain-dependent weighted Poincar\'e inequality \eqref{ch07:equation:organic-n2-domain-poincare}. The tensor computation \eqref{ch07:equation:simons-tensor-prelim} is the curvature identity subsequently linearized in \eqref{ch07:equation:moser-linearized-valid}.

The dimension-dependent constants are the radial Hardy constant $(n-4)^2/4$ for $n>4$, the Allard smallness $\varepsilon_A(n)$, the Bellettini smallness $\epsilon_0(n)$, and the Clifford stability margin $(2m-3)^2/4-2(m-1)$. Each remaining mean-value constant retains its stated dependence on the local Sobolev geometry.

\subsection{Scaling and cone quadratic forms}\label{ch07:section:preliminaries}
Throughout the paper, $r:M^n\to\mathbb R^{n+1}$ is a minimal immersion and $g=r^*\delta$. On $M_*=M\setminus r^{-1}(0)$, the position vector admits the decomposition $r=r^T+\langle r,\nu\rangle\nu$. Thus
\begin{equation}\label{ch07:equation:prelim-decomposition}
w=|r|^2=|r^T|^2+\langle r,\nu\rangle^2,
\qquad |r^T|^2\le w.
\end{equation}
Minimality yields $\Delta_gr^\alpha=0$ for every coordinate $r^\alpha$. Consequently,
\begin{equation}\label{ch07:equation:prelim-delta-w-detail}
\Delta_gw
=2\sum_{\alpha=1}^{n+1}|\nabla_gr^\alpha|^2+2\sum_{\alpha=1}^{n+1}r^\alpha\Delta_gr^\alpha
=2n,
\end{equation}
and hence
\begin{equation}\label{ch07:equation:prelim-divergence-rT}
\operatorname{div}_g(r^T)=\frac12\Delta_gw=n.
\end{equation}
The Jacobi operator is $L_g=-\Delta_g-|A|^2$, with
\begin{equation}\label{ch07:equation:normalized-prelim-stability}
Q(\varphi)=\int_M(|\nabla_g\varphi|^2-|A|^2\varphi^2)dV_g
=\int_M\varphi L_g\varphi\,dV_g .
\end{equation}
Simons' identity has the form
\begin{equation}\label{ch07:equation:prelim-simons-detail}
\Delta_gA+|A|^2A=0,
\qquad \frac12\Delta_g|A|^2=|\nabla_gA|^2-|A|^4 .
\end{equation}

\begin{definition}\label{ch07:definition:normalized-defect-detail}
For $q>0$, $p>0$, and $R>0$, we use the moments $I_{q,p}$ and link energies $E_{\Sigma,p}$ from \eqref{ch07:equation:background-moment-notation}, together with the normalized defect \eqref{ch07:equation:organic-background-defect}. The annular integral $I_{q,p}(M;\delta,R)$ has the meaning in \eqref{ch07:equation:background-truncated-moment-notation}. When $p=2$, we continue to abbreviate $I_q=I_{q,2}$, $\mathcal D_q=\mathcal D_{q,2}$, and $E_\Sigma=E_{\Sigma,2}$.
\end{definition}

\begin{lemma}\label{ch07:lemma:defect-scaling-detail}
Under $M_\lambda=\lambda M$, $\mathcal D_{q,p}$ is invariant.
\end{lemma}
\begin{proof}
Write $r_\lambda=\lambda r$. In a local orthonormal frame, the second fundamental form scales as $\lambda^{-1}$ and the induced metric scales as $\lambda^2$. Therefore
\begin{equation}\label{ch07:equation:scaling-curvature-detail}
|r_\lambda|^{-q}=\lambda^{-q}|r|^{-q},
\qquad |A_\lambda|^p=\lambda^{-p}|A|^p,
\qquad dV_\lambda=\lambda^n dV_g .
\end{equation}
Multiplying the three identities yields
\begin{equation}\label{ch07:equation:scaling-integrand-detail}
|r_\lambda|^{-q}|A_\lambda|^p dV_\lambda
=\lambda^{n-q-p}|r|^{-q}|A|^p dV_g .
\end{equation}
Integration over $\lambda M\cap B_{\lambda R}$ yields
\begin{equation}\label{ch07:equation:scaling-iqp-detail}
I_{q,p}(\lambda M;\lambda R)=\lambda^{n-q-p}I_{q,p}(M;R).
\end{equation}
Finally,
\begin{equation}\label{ch07:equation:scaling-dqp-detail}
\mathcal D_{q,p}(\lambda M;\lambda R)
=(\lambda R)^{q+p-n}\lambda^{n-q-p}I_{q,p}(M;R)
=\mathcal D_{q,p}(M;R).
\end{equation}
\end{proof}

\begin{lemma}\label{ch07:lemma:cone-stability-polar-detail}
For an $n$-dimensional minimal cone $C$ with smooth link $\Sigma$, stability away from the vertex is equivalent to
\begin{equation}\label{ch07:equation:cone-stability-criterion-detail}
\mu_1(-\Delta_\Sigma-|A_\Sigma|^2)\ge-\frac{(n-2)^2}{4}.
\end{equation}
\end{lemma}
\begin{proof}
In polar coordinates $(t,\omega)$,
\begin{equation}\label{ch07:equation:cone-jacobi-polar-detail}
L_C=-\partial_t^2-\frac{n-1}{t}\partial_t+t^{-2}(-\Delta_\Sigma-|A_\Sigma|^2).
\end{equation}
Thus the stability quadratic form is
\begin{equation}\label{ch07:equation:cone-quadratic-detail}
Q(\varphi)=\int_0^\infty\int_\Sigma\left(|\partial_t\varphi|^2+t^{-2}|\nabla_\Sigma\varphi|^2-t^{-2}|A_\Sigma|^2\varphi^2\right)t^{n-1}d\sigma dt.
\end{equation}
Set $\mu=\mu_1(-\Delta_\Sigma-|A_\Sigma|^2)$. The angular Rayleigh quotient yields
\begin{equation}\label{ch07:equation:cone-angular-detail}
Q(\varphi)\ge\int_0^\infty\int_\Sigma\left(t^{n-1}|\partial_t\varphi|^2+\mu t^{n-3}\varphi^2\right)d\sigma dt.
\end{equation}
The sharp radial Hardy inequality is
\begin{equation}\label{ch07:equation:cone-radial-hardy-detail}
\int_0^\infty t^{n-1}|\partial_t f|^2dt
\ge\frac{(n-2)^2}{4}\int_0^\infty t^{n-3}f^2dt.
\end{equation}
Substitution yields sufficiency. For necessity, take an angular ground state $\psi$ and $f(t)\psi(\omega)$, with logarithmic radial cutoffs approaching equality in \eqref{ch07:equation:cone-radial-hardy-detail}. If $\mu+(n-2)^2/4<0$, these functions make $Q$ negative.
\end{proof}

\medskip
On $C\setminus\{0\}$, write $g_C=dt^2+t^2g_\Sigma$ and let $J_\Sigma=-\Delta_\Sigma-|A_\Sigma|^2$. Since $|A_C|^2(t\omega)=t^{-2}|A_\Sigma|^2(\omega)$,
\begin{equation}\label{ch07:equation:organic-polar-jacobi}
L_C=-\Delta_C-|A_C|^2
=-\partial_t^2-\frac{n-1}{t}\partial_t+t^{-2}J_\Sigma .
\end{equation}
The operator $J_\Sigma$ used for stability of the cone is not the link's own stability operator $-\Delta_\Sigma-|A_\Sigma|^2-(n-1)$. The additional spherical Ricci term belongs to variations of $\Sigma$ as a hypersurface of $S^n$, not to the quadratic form of $C$ in Euclidean space.

Let $0=\lambda_0(-\Delta_\Sigma)<\lambda_1(-\Delta_\Sigma)\le\cdots$ be the Laplace eigenvalues, and choose an orthonormal basis $\{\psi_j\}$ of corresponding eigenfunctions. Then
\[
J_\Sigma\psi_j=\mu_j\psi_j,
\qquad \mu_j=\lambda_j(-\Delta_\Sigma)-|A_\Sigma|^2
\]
when $|A_\Sigma|^2$ is constant; in general the $\mu_j$ are instead the eigenvalues of $J_\Sigma$. Separation of variables $\varphi=t^\alpha\psi_j$ yields
\begin{equation}\label{ch07:equation:organic-indicial-derivation}
\begin{aligned}
L_C(t^\alpha\psi_j)
&=\left[-\alpha(\alpha-1)-(n-1)\alpha+\mu_j\right]t^{\alpha-2}\psi_j\\
&=\left[-\alpha(\alpha+n-2)+\mu_j\right]t^{\alpha-2}\psi_j .
\end{aligned}
\end{equation}
Hence the indicial equation is
\begin{equation}\label{ch07:equation:organic-indicial-equation}
\alpha(\alpha+n-2)=\mu_j,
\qquad
\alpha_j^\pm=\frac{-(n-2)\pm\sqrt{(n-2)^2+4\mu_j}}2 .
\end{equation}
The discriminant $(n-2)^2+4\mu_1$ is nonnegative exactly when the stability margin in Lemma~\ref{ch07:lemma:cone-stability-polar-detail} is nonnegative. Thus real indicial roots and stability are two manifestations of the same Hardy threshold; neither asserts that $J_\Sigma$ itself must be nonnegative.

\begin{proposition}\label{ch07:proposition:organic-sharp-radial-reduction}
For $\varphi\in C_c^\infty(C\setminus\{0\})$, let $\mu_1=\mu_1(J_\Sigma)$. Then
\begin{equation}\label{ch07:equation:organic-cone-q-lower}
Q_C(\varphi)\ge
\left(\mu_1+\frac{(n-2)^2}{4}\right)
\int_0^\infty\int_\Sigma t^{n-3}\varphi^2d\sigma\,dt .
\end{equation}
Moreover, the coefficient is optimal: if $\mu_1+(n-2)^2/4<0$, there are compactly supported functions on the punctured cone with $Q_C(\varphi)<0$.
\end{proposition}
\begin{proof}
Expanding the metric and curvature yields
\begin{equation}\label{ch07:equation:organic-cone-q-restart}
Q_C(\varphi)=\int_0^\infty\int_\Sigma
\left(t^{n-1}|\partial_t\varphi|^2
+t^{n-3}|\nabla_\Sigma\varphi|^2
-t^{n-3}|A_\Sigma|^2\varphi^2\right)d\sigma\,dt .
\end{equation}
For each fixed $t$, the Rayleigh quotient of $J_\Sigma$ yields
\[
\int_\Sigma\left(|\nabla_\Sigma\varphi|^2-|A_\Sigma|^2\varphi^2\right)d\sigma
\ge\mu_1\int_\Sigma\varphi^2d\sigma .
\]
Consequently,
\[
Q_C(\varphi)\ge
\int_0^\infty\int_\Sigma
\left(t^{n-1}|\partial_t\varphi|^2+\mu_1t^{n-3}\varphi^2\right)d\sigma\,dt .
\]
For each fixed $\omega$, the sharp one-dimensional Hardy inequality in the measure $t^{n-1}dt$ states
\[
\int_0^\infty t^{n-1}|\partial_t\varphi|^2dt
\ge\frac{(n-2)^2}{4}\int_0^\infty t^{n-3}\varphi^2dt .
\]
Integration over $\Sigma$ proves \eqref{ch07:equation:organic-cone-q-lower}.

For optimality, let $\psi$ be a normalized ground state of $J_\Sigma$ and take $\varphi(t,\omega)=f(t)\psi(\omega)$. Orthonormality reduces the quadratic form to
\begin{equation}\label{ch07:equation:organic-radial-ground-state-q}
Q_C(f\psi)=\int_0^\infty
\left(t^{n-1}|f'|^2+\mu_1t^{n-3}f^2\right)dt .
\end{equation}
Set $a=(n-2)/2$ and $f=t^{-a}\chi$, where $\chi$ is a logarithmic cutoff equal to one on $[j^{-1},j]$, supported in $[j^{-2},j^2]$, and satisfying
\[
|\chi'(t)|\le \frac{C}{t\log j}
\]
on each of the two transition intervals. The denominator satisfies
\begin{equation}\label{ch07:equation:organic-hardy-sequence-denominator}
\int_0^\infty t^{n-3}f^2dt
=\int_0^\infty t^{-1}\chi(t)^2dt
\asymp\log j .
\end{equation}
The ground-state profile $t^{-a}$ attains equality in the formal Hardy computation. The additional cutoff terms are bounded by
\begin{equation}\label{ch07:equation:organic-hardy-sequence-cutoff-error}
\int_0^\infty t^{n-1}t^{-2a}|\chi'|^2dt
\le\frac{C}{\log^2j}\int_{\text{transitions}}t^{-1}dt
\le\frac{C}{\log j},
\end{equation}
and the mixed term is $O(1)$ after integration by parts. Therefore the radial quotient in \eqref{ch07:equation:organic-radial-ground-state-q} tends to $(n-2)^2/4+\mu_1$. If this limit is negative, sufficiently large $j$ yields a negative compactly supported variation.
\end{proof}

\medskip
The relation between a positive Jacobi function and stability can be checked directly by integration by parts. Suppose $u>0$ and $L_gu=0$. For $v\in C_c^\infty(M)$, set $\psi=uv$. Then
\[
|\nabla_g\psi|^2
=u^2|\nabla_gv|^2+2uv\langle\nabla_gu,\nabla_gv\rangle_g+v^2|\nabla_gu|^2 .
\]
Since $2uv\langle\nabla u,\nabla v\rangle=u\langle\nabla u,\nabla(v^2)\rangle$, integration by parts yields
\begin{equation}\label{ch07:equation:organic-ground-state-cross}
\int_M2uv\langle\nabla u,\nabla v\rangle dV_g
=-\int_Mv^2|\nabla u|^2dV_g-\int_Muv^2\Delta_gu\,dV_g .
\end{equation}
The $v^2|\nabla u|^2$ terms cancel, leaving
\begin{equation}\label{ch07:equation:organic-ground-state-q}
Q(\psi)=\int_Mu^2|\nabla_gv|^2dV_g
-\int_Muv^2(\Delta_gu+|A|^2u)dV_g
=\int_Mu^2|\nabla_gv|^2dV_g\ge0 .
\end{equation}
Every step is local and uses only compact support of $\psi$. A positive Jacobi function is therefore sufficient for stability, independently of the link's own stability operator.

Translations and dilations provide two distinct examples. For $r_t=r+ta$,
\[
\left.\partial_t r_t\right|_{t=0}=a,
\qquad \varphi_a=\langle a,\nu\rangle,
\]
whereas for $r_t=(1+t)r$,
\[
\left.\partial_t r_t\right|_{t=0}=r,
\qquad \varphi_{\mathrm{dil}}=\langle r,\nu\rangle .
\]
Both are Jacobi functions because each family is a one-parameter family of minimal immersions. The support function therefore comes from dilation, while $\langle a,\nu\rangle$ comes from translation.

\begin{example}\label{ch07:example:organic-clifford-indicial-roots}
For $\Sigma=S^{m-1}(1/\sqrt2)\times S^{m-1}(1/\sqrt2)$, the constant function is a ground state of $J_\Sigma$ and
\[
\mu_1=-2(m-1),\qquad n-2=2m-3 .
\]
The indicial discriminant is
\begin{equation}\label{ch07:equation:organic-clifford-discriminant}
(2m-3)^2-8(m-1)=4m^2-20m+17 .
\end{equation}
For $m=2$ and $m=3$ this equals $-7$, and hence the roots are nonreal and the cone is unstable. For $m=4$ it equals $1$, and the two roots solve
\[
\alpha(\alpha+5)=-6,
\qquad \alpha=-2\ \text{or}\ \alpha=-3 .
\]
Both roots are real, and the stability margin is $1/4$. For all $m\ge4$, \eqref{ch07:equation:organic-clifford-discriminant} is nonnegative. This calculation is consistent with the area-minimizing property of the higher-dimensional Simons cones \cite{ch07:Davini2004}: the quadratic form establishes stability, while calibration establishes area minimization.
\end{example}

For a flat hyperplane, $\Sigma=S^{n-1}$, $A_\Sigma=0$, and $\mu_j=j(j+n-2)$. The lowest indicial roots are
\[
\mu_0=0:\quad \alpha=0,\ 2-n;
\qquad
\mu_1=n-1:\quad \alpha=1,\ 1-n .
\]
The roots $0$ and $1$ correspond respectively to constant and linear normal speeds on the hyperplane, in agreement with translation and rotation Jacobi fields. The negative roots describe the dual decaying modes on the punctured cone. This elementary check fixes the sign in \eqref{ch07:equation:organic-indicial-equation}: replacing $\mu_j$ by $-\mu_j$ would be incompatible with these explicit Jacobi functions.

\medskip
Throughout this paper, stability of a cone means nonnegativity of $Q_C$ for compactly supported smooth variations on the punctured cone. When area-minimization is asserted, it is a separate property established by calibration or by the cited classification. A nonflat minimizing cone can be stable in this punctured sense and still have a nonremovable vertex. This distinction is essential for the Clifford examples and the subsequent tangent-cone analysis.

\section{Weighted Regularity and Normalized Curvature Defects}\label{ch07:section:weighted-choi-schoen-main-theorem}
With the radial identities in place, we now compare the weighted estimates with the normalized moments. Their scaling bookkeeping is common, but their analytic conclusions are different.

\subsection{Preliminary definitions and lemmas}\label{ch07:subsection:preliminary-definitions-lemmas}
On $M_*$ the radial weight and its derivatives satisfy
\begin{equation}\label{ch07:equation:main-weight-identities}
w=|r|^2,\qquad \nabla_gw=2r^T,\qquad \Delta_gw=2n,\qquad \operatorname{div}_g(r^T)=n.
\end{equation}

\medskip
\begin{lemma}\label{ch07:lemma:simons-identity-minimal-hypersurface}
For a minimal hypersurface in Euclidean space,
\begin{equation}\label{ch07:equation:simons-differential-identity}
\Delta_gA+|A|_g^2A=0,
\qquad
\frac12\Delta_g|A|_g^2=|\nabla_gA|_g^2-|A|_g^4.
\end{equation}
\end{lemma}
\begin{proof}
Let $\{e_i\}$ be a local orthonormal frame with $\nabla_{e_i}e_j=0$ at the point under consideration. Codazzi's equation and the Ricci commutation formula yield
\begin{equation}\label{ch07:equation:simons-proof-commutation}
\Delta_gA_{ij}=\nabla_i\nabla_jH+H(A^2)_{ij}-|A|_g^2A_{ij}.
\end{equation}
Indeed, the two curvature contractions are $H(A^2)_{ij}-(A^3)_{ij}$ and $(A^3)_{ij}-|A|_g^2A_{ij}$. Setting $H=0$ and contracting with $A$ proves the scalar identity.
\end{proof}

\begin{lemma}\label{ch07:lemma:weighted-hardy-inequality-radial}
For every minimal immersion $M^n$ with $n>4$ and every $\varphi\in C_c^\infty(M_*)$,
\begin{equation}\label{ch07:equation:radial-weighted-hardy-inequality}
\int_Mw^{-1}|\nabla_g\varphi|_g^2dV_g
\ge\frac{(n-4)^2}{4}\int_Mw^{-2}\varphi^2dV_g.
\end{equation}
\end{lemma}
\begin{proof}
Put $s=|r^T|^2\le w$. Since $\varphi$ is supported away from $r^{-1}(0)$, the vector field $\varphi^2w^{-2}r^T$ is smooth and compactly supported. The divergence theorem and $\operatorname{div}_g(r^T)=n$ yield
\begin{equation}\label{ch07:equation:hardy-divergence-expansion}
0=\int_M\left(2\varphi w^{-2}\langle\nabla_g\varphi,r^T\rangle_g
+n\varphi^2w^{-2}-4\varphi^2w^{-3}s\right)dV_g.
\end{equation}
Define
\begin{equation}\label{ch07:equation:hardy-IAB}
I=\int_Mw^{-1}|\nabla_g\varphi|_g^2dV_g,
\qquad
A=\int_Mw^{-2}\varphi^2dV_g,
\qquad
B=\int_Mw^{-3}s\varphi^2dV_g\le A.
\end{equation}
Equation \eqref{ch07:equation:hardy-divergence-expansion} and $B\le A$ yield
\begin{equation}\label{ch07:equation:hardy-main-comparison}
(n-4)A
\le nA-4B
=-2\int_M\varphi w^{-2}\langle\nabla_g\varphi,r^T\rangle_gdV_g
\le2I^{1/2}B^{1/2}
\le2I^{1/2}A^{1/2}.
\end{equation}
If $A>0$, division by $A^{1/2}$ and squaring prove \eqref{ch07:equation:radial-weighted-hardy-inequality}; if $A=0$, then $\varphi\equiv0$ and the inequality is immediate. The exponent $n>4$ is essential: this argument yields no positive left-hand coefficient when $n\le4$.
\end{proof}

\begin{lemma}\label{ch07:lemma:bilipschitz-intrinsic-euclidean-distance-stable-lowdim}
Assume $\mathrm{SB}(n)$ and let $M^n$ be a complete, connected, two-sided stable minimal immersion. Then $r$ is a global isometry onto an affine hyperplane and
\begin{equation}\label{ch07:equation:bilipschitz-distance-bound}
|r(x)-r(y)|=d_g(x,y),\qquad x,y\in M.
\end{equation}
\end{lemma}
\begin{proof}
By $\mathrm{SB}(n)$, the image is an affine hyperplane and $A\equiv0$. A complete connected totally geodesic local isometry onto a simply connected Euclidean hyperplane is a covering map, hence a global isometry.
\end{proof}

\begin{lemma}\label{ch07:lemma:stable-minimal-cone-lowdim-classification}
For an $n$-dimensional minimal cone $C$ with smooth link $\Sigma$, stability away from the vertex is equivalent to
\begin{equation}\label{ch07:equation:cone-stability-spectral-criterion}
\mu_1(-\Delta_\Sigma-|A_\Sigma|^2)\ge-\frac{(n-2)^2}{4}.
\end{equation}
In particular, every nonflat stable minimal cone has $n\ge7$ \cite{ch08:Simons1968}.
\end{lemma}
\begin{proof}
In polar coordinates,
\begin{equation}\label{ch07:equation:cone-quadratic-form-polar}
Q(\varphi)=\int_0^\infty\int_\Sigma\left(|\partial_t\varphi|^2+t^{-2}|\nabla_\Sigma\varphi|^2-t^{-2}|A_\Sigma|^2\varphi^2\right)t^{n-1}d\sigma dt.
\end{equation}
With $\mu=\mu_1(-\Delta_\Sigma-|A_\Sigma|^2)$, the angular Rayleigh quotient and the sharp radial Hardy inequality yield
\begin{equation}\label{ch07:equation:cone-radial-hardy}
Q(\varphi)\ge\left(\mu+\frac{(n-2)^2}{4}\right)\int_0^\infty\int_\Sigma t^{n-3}\varphi^2d\sigma dt.
\end{equation}
This proves sufficiency. Angular ground states and logarithmic radial cutoffs approaching Hardy equality prove necessity.
\end{proof}

\begin{lemma}\label{ch07:lemma:conical-singularity-removability-allard-criterion}
Let $V$ be a stationary integral $n$-varifold in a neighborhood of $0$, with $0\in\operatorname{spt}\|V\|$ and density at least one $\|V\|$-almost everywhere. There is $\varepsilon_A(n)>0$ such that if
\begin{equation}\label{ch07:equation:allard-density-smallness}
\frac{\|V\|(B_\rho(0))}{\omega_n\rho^n}<1+\varepsilon_A(n)
\end{equation}
for some $\rho>0$, then $V$ is a smooth embedded minimal hypersurface near $0$. Conversely, a smooth multiplicity-one extension across $0$ has density one and mass ratios tending to one.
\end{lemma}
\begin{proof}
The first assertion is Allard's regularity theorem \cite{ch08:Allard1972}. The converse follows from the local graphical representation of a smooth embedded hypersurface.
\end{proof}

\begin{remark}
De Lellis' exposition of Allard regularity uses mass and excess smallness \cite{ch07:DeLellisAllardNotes}, while our normalized defect measures link curvature. Flat tangent cones can therefore be handled by Allard's density hypothesis, and nonflat cones are detected by $\mathcal D_q$. These mechanisms are complementary.
\end{remark}

\begin{remark}\label{ch07:remark:l2-removability-not-iff}
For the five-dimensional Clifford cone over $S^2(1/\sqrt2)\times S^2(1/\sqrt2)$, one has $|A|^2=4t^{-2}$ and
\begin{equation}\label{ch07:equation:clifford-five-l2-finite}
\int_{B_\varepsilon}(|A|^2)^2dV=16\operatorname{Vol}(\Sigma)\int_0^\varepsilon dt<\infty.
\end{equation}
Its vertex is nonremovable because its link is not a great sphere. Thus finite $L^2$ curvature does not supply an if-and-only-if removability criterion.
\end{remark}

\begin{lemma}\label{ch07:lemma:scaling-geometric-quantity-identities}
Under $r_\sigma=\sigma^{-1}r$ and $g_\sigma=\sigma^{-2}g$,
\begin{equation}\label{ch07:equation:scaling-proof-a-norm}
|A_{g_\sigma}|_{g_\sigma}^2=\sigma^2|A|_g^2,
\qquad dV_{g_\sigma}=\sigma^{-n}dV_g,
\qquad w_\sigma=\sigma^{-2}w.
\end{equation}
Minimality and stability are preserved.
\end{lemma}
\begin{proof}
The inverse metric scales by $\sigma^2$, the second fundamental form by $\sigma^{-1}$, and the volume determinant by $\sigma^{-2n}$. Substitution proves all three identities.
\end{proof}

\begin{lemma}\label{ch07:lemma:subharmonic-mean-value-inequality-curvature}
Let $B_R^g(x_0)$ have compact closure in a minimal hypersurface and let $u\ge0$ satisfy $\Delta_gu\ge-\lambda u$. Then
\begin{equation}\label{ch07:equation:subharmonic-mean-value-curvature}
u(x_0)\le\frac{C}{\mathcal H^n(B_R^g(x_0))}\int_{B_R^g(x_0)}u\,dV_g,
\end{equation}
where $C$ depends on $n$, $\lambda R^2$, and the local Michael--Simon Sobolev constants.
\end{lemma}
\begin{proof}
This is the mean-value estimate obtained by Moser iteration from the Michael--Simon Sobolev inequality \cite{ch08:MichaelSimon1973,ch07:Brendle2021}; its constant depends on the local geometry.
\end{proof}

\begin{remark}
Brendle's Sobolev inequality supplies functional-analytic background for mean-value and $L^p$ estimates \cite{ch07:Brendle2021}. Our use of $\mathcal D_{q,p}$ is radial and homogeneity-driven, and hence the critical exponent $n-p$ has a geometric origin distinct from the Sobolev exponent.
\end{remark}

\medskip
\begin{proposition}\label{ch07:proposition:weighted-scaling-normalization}
For $w_q=|r|^q$, let $I_q(M)=\int_Mw_q^{-1}|A|^2dV_g$. Under $M\mapsto\lambda M$,
\begin{equation}\label{ch07:equation:weighted-integral-scaling-general-q}
I_q(\lambda M)=\lambda^{n-q-2}I_q(M).
\end{equation}
In particular, $I_q$ is scale invariant precisely when $q=n-2$.
\end{proposition}
\begin{proof}
Dilation contributes $\lambda^{-q}$ to $w_q^{-1}$, $\lambda^{-2}$ to $|A|^2$, and $\lambda^n$ to $dV_g$.
\end{proof}

As an application of Bellettini's Theorem~3, we obtain the following weighted comparison.
\begin{theorem}\label{ch07:theorem:weighted-choi-schoen-local-regularity-lowdim}
Let $n\le6$ and let $M$ be a properly immersed two-sided stable minimal hypersurface in $B_{2R}(0)$ with $0\in M$. There are dimensional constants $\epsilon_0(n)>0$ and $c(n)<\infty$ such that, if
\begin{equation}\label{ch07:equation:weighted-small-integral-hypothesis}
I_{n-2}(R):=\int_{M\cap B_{2R}(0)}|r|^{2-n}|A|^2dV_g\le\epsilon_0(n),
\end{equation}
then for every $x\in M\cap B_{R/2}(0)$,
\begin{equation}\label{ch07:equation:weighted-pointwise-curvature-bound-conclusion}
|A|(x)\le\frac{c(n)}{R}\left((2R)^{2-n}\int_{M\cap B_{2R}(0)}|A|^2dV_g\right)^{1/2}
\le\frac{c(n)}{R}I_{n-2}(R)^{1/2}.
\end{equation}
\end{theorem}
\begin{proof}
On $B_{2R}(0)$ we have $|r|\le2R$, and therefore $|r|^{2-n}\ge(2R)^{2-n}$. It follows that
\begin{equation}\label{ch07:equation:weighted-bellettini-comparison}
(2R)^{-(n-2)}\int_{M\cap B_{2R}(0)}|A|^2dV_g\le I_{n-2}(R)\le\epsilon_0(n).
\end{equation}
Thus Bellettini's Theorem~3 applies directly and yields \eqref{ch07:equation:weighted-pointwise-curvature-bound-conclusion} \cite{ch10:Bellettini2025}. Proposition~\ref{ch07:proposition:weighted-scaling-normalization} shows that the smallness condition and both sides of the conclusion have consistent scaling. When $n=4$, $|r|^{2-n}=|r|^{-2}=w^{-1}$.
\end{proof}

\begin{remark}
Bellettini's Theorem~3 assumes
\[
(2R)^{-(n-2)}\int_{B_{2R}}|A|^2\le\epsilon_0(n).
\]
On $B_{2R}$, $|r|^{2-n}\ge(2R)^{2-n}$, and hence the weighted integral $I_{n-2}$ dominates Bellettini's scale-invariant left-hand side. This is a direct comparison with Bellettini's Theorem~3 \cite{ch10:Bellettini2025}. The normalized defect adds the independent conclusion that nonflat exact cones have logarithmically divergent critical integrals. Whether $w=|r|^2$ admits an equally strong Choi--Schoen estimate outside dimension four remains an open question within this framework.
\end{remark}
\medskip
Choose a local orthonormal frame with $\nabla_{e_i}e_j=0$ at the point under consideration. Codazzi's equation yields
\begin{equation}\label{ch07:equation:simons-codazzi-detailed}
\nabla_kA_{ij}=\nabla_iA_{kj}=\nabla_jA_{ki}.
\end{equation}
Expanding the Laplacian yields
\begin{equation}\label{ch07:equation:simons-laplacian-expand-detailed}
\frac12\Delta_g|A|^2
=|\nabla A|^2+\sum_{i,j,k}A_{ij}\nabla_k\nabla_kA_{ij}.
\end{equation}
By Codazzi's equation,
\begin{equation}\label{ch07:equation:simons-covariant-swap-detailed}
\nabla_k\nabla_kA_{ij}
=\nabla_k\nabla_iA_{kj}
=\nabla_i\nabla_kA_{kj}
+\text{curvature terms}.
\end{equation}
Minimality yields $\nabla_kA_{kj}=\nabla_jH$. The two curvature contractions are
\begin{equation}\label{ch07:equation:simons-curvature-one-detailed}
H(A^2)_{ij}-(A^3)_{ij},
\qquad
(A^3)_{ij}-|A|^2A_{ij}.
\end{equation}
Their sum is $H(A^2)_{ij}-|A|^2A_{ij}$. Therefore
\begin{equation}\label{ch07:equation:simons-tensor-laplacian-detailed}
\Delta_gA_{ij}
=\nabla_i\nabla_jH+H(A^2)_{ij}-|A|^2A_{ij}.
\end{equation}
For a minimal hypersurface, $H=0$, and contraction with $A$ proves
\begin{equation}\label{ch07:equation:simons-scalar-detailed}
\frac12\Delta_g|A|^2=|\nabla A|^2-|A|^4.
\end{equation}
Here $|A|^4=(\sum_{i,j}A_{ij}^2)^2$, which is distinct from $\operatorname{tr}(A^4)$.

Proposition~\ref{ch07:proposition:weighted-scaling-normalization} selects $q=n-2$ as the scale-invariant exponent. For $q=2$, the scaling factor is $\lambda^{n-4}$, and hence the original weight is scale invariant only in dimension four.

\medskip

For $p>0$, homogeneity yields
\[
I_{q,p}(C;R)=E_{\Sigma,p}\int_0^Rt^{n-q-p-1}dt.
\]
The critical relation is exactly $q=n-p$, with finite normalized ratio below it, logarithmic divergence at it, and power divergence above it.

\medskip

On an exact cone, the original weight gives
\begin{equation}\label{ch07:equation:original-weight-cone-preview}
\int_{C\cap B_\varepsilon}w^{-1}|A|^2dV
=E_\Sigma\int_0^\varepsilon t^{n-5}dt.
\end{equation}
Thus $n>4$ yields $E_\Sigma\varepsilon^{n-4}/(n-4)$, $n=4$ yields logarithmic divergence, and $n<4$ yields power divergence. This is why the normalized defect $R^{4-n}I_2$ is needed.

For the general moment $I_{q,p}$, the scalings $|A_C|^p=t^{-p}|A_\Sigma|^p$ and $|r|^{-q}=t^{-q}$ combine with $t^{n-1}dt$ to produce $t^{n-q-p-1}dt$. Consequently, \eqref{ch07:equation:original-weight-cone-preview} is simply the case $q=p=2$ of the general radial computation, whose critical relation is $q=n-p$.

\medskip

Under $M\mapsto\lambda M$, $w_q^{-1}|A|^2dV$ acquires $\lambda^{n-q-2}$. The scale-invariant choice is $q=n-2$, not $q=4-n$. For $q=2$, the auxiliary pointwise function $F=(\varepsilon-|r|)^2w^{-1}|A|^2$ scales by $\lambda^{-2}$.

\medskip

\subsection{The exact-cone trichotomy}\label{ch07:section:exact-cones}
For an exact cone, every weighted moment reduces to a one-dimensional integral. This section computes all three regimes without suppressing the critical case.

\begin{proposition}\label{ch07:theorem:exact-cone-trichotomy}
Let $C^n$ be a minimal cone with link $\Sigma$ and set $E_\Sigma=\int_\Sigma|A_\Sigma|^2d\sigma$. Then
\begin{equation}\label{ch07:equation:main-exact-integral}
I_q(C;R)=E_\Sigma\int_0^Rt^{n-q-3}dt.
\end{equation}
When $C$ is nonflat, $\mathcal D_q(C;R)=E_\Sigma/(n-q-2)$ when $q<n-2$, logarithmic divergence occurs when $q=n-2$, and $\mathcal D_q(C;R)\to+\infty$ when $q>n-2$. When $C$ is flat, $\mathcal D_q(C;R)=0$ for every $q$.
\end{proposition}
\begin{proof}
We start with the parametrization $x=t\omega$ of $C\setminus\{0\}$. Then
\begin{equation}\label{ch07:equation:exact-cone-factors-detail}
|r|=t,\qquad |A_C|^2=t^{-2}|A_\Sigma(\omega)|^2,
\qquad dV_C=t^{n-1}dt\,d\sigma .
\end{equation}
For every $q>0$,
\begin{equation}\label{ch07:equation:exact-radial-integrand-detail}
|r|^{-q}|A_C|^2dV_C
=t^{-q}t^{-2}|A_\Sigma|^2t^{n-1}dt\,d\sigma
=t^{n-q-3}|A_\Sigma|^2dt\,d\sigma .
\end{equation}
Integration over $\Sigma$ yields
\begin{equation}\label{ch07:equation:main-exact-integral-detail}
I_q(C;R)=E_\Sigma\int_0^Rt^{n-q-3}dt.
\end{equation}
If $q<n-2$, then $n-q-3>-1$. Hence
\begin{equation}\label{ch07:equation:exact-subcritical-integral-detail}
I_q(C;R)=E_\Sigma\left[\frac{t^{n-q-2}}{n-q-2}\right]_{t=0}^{t=R}
=\frac{E_\Sigma}{n-q-2}R^{n-q-2}.
\end{equation}
Multiplication by $R^{q+2-n}$ yields
\begin{equation}\label{ch07:equation:exact-subcritical-defect-detail}
\mathcal D_q(C;R)=\frac{E_\Sigma}{n-q-2}.
\end{equation}
If $q=n-2$, then $n-q-3=-1$, and truncation at $\delta$ yields
\begin{equation}\label{ch07:equation:exact-critical-integral-detail}
I_{n-2}(C;\delta,R)=E_\Sigma\int_\delta^Rt^{-1}dt
=E_\Sigma\log(R/\delta).
\end{equation}
Consequently,
\begin{equation}\label{ch07:equation:exact-critical-ratio-detail}
\frac{I_{n-2}(C;\delta,R)}{\log(R/\delta)}=E_\Sigma .
\end{equation}
If $q>n-2$, then $n-q-3<-1$, and therefore
\begin{equation}\label{ch07:equation:exact-supercritical-defect-detail}
I_q(C;\delta,R)
=\frac{E_\Sigma}{q+2-n}\left(\delta^{n-q-2}-R^{n-q-2}\right)
\longrightarrow+\infty\qquad(\delta\downarrow0),
\end{equation}
and hence $\mathcal D_q(C;R)=+\infty$, and $\delta^{q+2-n}I_q(C;\delta,R)\to E_\Sigma/(q+2-n)$.
When $C$ is flat, $E_\Sigma=0$, and each formula vanishes identically. This proves all three alternatives and the flat-cone exception.
\end{proof}

\begin{remark}
Colombo--Edelen--Spolaor study polyhedral cones and their strata \cite{ch07:ColomboEdelenSpolaor2022}. Polyhedral geometry requires cycle structure and net analysis that is absent from the smooth-link formula $\mathcal D_q=E_\Sigma/(n-q-2)$. Extending the normalized defect to that setting would require additional angular measurability assumptions.
\end{remark}

\subsection{Asymptotic-cone error expansion}\label{ch07:section:asymptotic-cones}
The next proof separates the leading homogeneous term from every perturbation term. This is necessary because an error in the volume form is not automatically negligible when multiplied by a singular weight.

\begin{proof}[Proof of Theorem~\ref{ch07:theorem:asymptotic-renormalization}]
We begin by writing the assumptions as
\begin{equation}\label{ch07:equation:asymptotic-error-functions-detail}
|A_M|^2(r,\omega)=r^{-2}(|A_\Sigma|^2+\eta_1(r,\omega)),
\qquad dV_M=r^{n-1}(1+\eta_2(r,\omega))dr\,d\sigma ,
\end{equation}
where $\eta_1,\eta_2=O(r^\alpha)$ uniformly in $\omega$. Multiplication yields
\begin{equation}\label{ch07:equation:asymptotic-full-product-detail}
\begin{aligned}
|r|^{-q}|A_M|^2dV_M
&=r^{-q-2}(|A_\Sigma|^2+\eta_1)r^{n-1}(1+\eta_2)dr\,d\sigma\\
&=r^{n-q-3}\left(|A_\Sigma|^2+\eta_1+\eta_2|A_\Sigma|^2+\eta_1\eta_2\right)dr\,d\sigma .
\end{aligned}
\end{equation}
Since $\eta_1\eta_2=O(r^{2\alpha})$, all three error terms are $O(r^\alpha)$. Thus
\begin{equation}\label{ch07:equation:asymptotic-short-product-detail}
|r|^{-q}|A_M|^2dV_M
=r^{n-q-3}(|A_\Sigma|^2+O(r^\alpha))dr\,d\sigma .
\end{equation}

For $q<n-2$, the leading integral is
\begin{equation}\label{ch07:equation:asymptotic-subcritical-leading-detail}
E_\Sigma\int_0^Rt^{n-q-3}dt
=\frac{E_\Sigma}{n-q-2}R^{n-q-2},
\end{equation}
and the error integral satisfies
\begin{equation}\label{ch07:equation:asymptotic-subcritical-error-detail}
\int_0^RO(t^{n-q-3+\alpha})dt
=O(R^{n-q-2+\alpha}).
\end{equation}
Multiplication by $R^{q+2-n}$ yields
\begin{equation}\label{ch07:equation:main-asymptotic-defect-detail}
\mathcal D_q(M;R)=\frac{E_\Sigma}{n-q-2}+O(R^\alpha).
\end{equation}

For $q=n-2$, equation \eqref{ch07:equation:asymptotic-short-product-detail} becomes
\begin{equation}\label{ch07:equation:asymptotic-critical-product-detail}
|r|^{2-n}|A_M|^2dV_M
=r^{-1}(|A_\Sigma|^2+O(r^\alpha))dr\,d\sigma .
\end{equation}
Integration from $\delta$ to $R$ yields
\begin{equation}\label{ch07:equation:asymptotic-critical-leading-detail}
I_{n-2}(M;\delta,R)
=E_\Sigma\log(R/\delta)+O(1).
\end{equation}
The error is uniformly bounded because
\begin{equation}\label{ch07:equation:asymptotic-critical-error-detail}
\int_\delta^RO(t^{\alpha-1})dt
=O(R^\alpha)+O(\delta^\alpha)=O(1).
\end{equation}
Dividing by $\log(R/\delta)$ yields
\begin{equation}\label{ch07:equation:asymptotic-critical-ratio-detail}
\frac{I_{n-2}(M;\delta,R)}{\log(R/\delta)}
=E_\Sigma+O\!\left(\frac1{\log(R/\delta)}\right).
\end{equation}
This proves the critical renormalization \eqref{ch07:equation:main-critical-limit}.

For $q>n-2$, we keep the lower cutoff. Integration of \eqref{ch07:equation:asymptotic-short-product-detail} from $\delta$ to $R$ yields
\begin{equation}\label{ch07:equation:asymptotic-supercritical-two-cutoffs}
I_q(M;\delta,R)
=\frac{E_\Sigma}{q+2-n}\delta^{n-q-2}
+o(\delta^{n-q-2}),
\end{equation}
where the fixed outer scale $R$ is suppressed in the little-$o$ notation. Indeed, after putting $\gamma=q+2-n$, the perturbation integral is $O(\delta^{\alpha-\gamma})+O(1)$ when $\alpha\ne\gamma$ and $O(\log(R/\delta))$ when $\alpha=\gamma$; both are $o(\delta^{-\gamma})$. Since $E_\Sigma>0$, the positive leading term dominates the error as $\delta\downarrow0$. Hence $I_q(M;R)=+\infty$, and multiplication by $R^{q+2-n}$ yields $\mathcal D_q(M;R)=+\infty$. This completes all three alternatives.
\end{proof}

\begin{remark}
The quadratic-cone theorem of Edelen--Spolaor describes a nearby varifold as a $C^{1,\alpha}$ perturbation of the cone or of a Hardt--Simon leaf \cite{ch07:EdelenSpolaor2023}. Our theorem instead assigns a normalized number to the cone and propagates it through explicit $C^{2,\alpha}$ asymptotic errors. This mechanism is distinct from a perturbation theorem.
\end{remark}

\subsection{General curvature moments}\label{ch07:section:general-moments}
The exponent $p$ changes only the radial power, not the normalization principle. The case $0<p<2$ requires a separate H\"older-power error estimate.

\begin{proposition}\label{ch07:theorem:exact-general-moment}
For every nonflat exact cone $C$,
\begin{equation}\label{ch07:equation:exact-general-radial-detail}
I_{q,p}(C;R)=E_{\Sigma,p}\int_0^Rt^{n-q-p-1}dt.
\end{equation}
Consequently, $\mathcal D_{q,p}$ has the critical exponent $q=n-p$.
\end{proposition}

\begin{proposition}\label{ch07:theorem:asymptotic-general-moment}
Assume \eqref{ch07:equation:main-asymptotic-assumption} and set $\beta=\alpha\min\{1,p/2\}$. Then, for $q<n-p$,
\begin{equation}\label{ch07:equation:asymptotic-general-defect}
\mathcal D_{q,p}(M;R)=\frac{E_{\Sigma,p}}{n-q-p}+O(R^\beta).
\end{equation}
At $q=n-p$, $I_{n-p,p}(M;\delta,R)=E_{\Sigma,p}\log(R/\delta)+O(1)$. For $q>n-p$ and $E_{\Sigma,p}>0$, $\mathcal D_{q,p}(M;R)\to+\infty$, and
\[
\lim_{\delta\downarrow0}\delta^{q+p-n}I_{q,p}(M;\delta,R)
=\frac{E_{\Sigma,p}}{q+p-n}.
\]
At the critical exponent, finiteness is equivalent to $E_{\Sigma,p}=0$.
\end{proposition}

\begin{proposition}\label{ch07:theorem:moment-trichotomy}
For every $p>0$, define $E_{\Sigma,p}=\int_\Sigma|A_\Sigma|^p d\sigma$. On a nonflat exact cone,
\begin{equation}\label{ch07:equation:intro-general-moment}
\mathcal D_{q,p}(C;R)=E_{\Sigma,p}/(n-q-p)
\quad(q<n-p),
\end{equation}
with logarithmic divergence at $q=n-p$ and power divergence at $q>n-p$. Moreover, every nonflat cone has infinite global weighted $L^p$ integral over both ends.
\end{proposition}

\begin{definition}\label{ch07:definition:general-moment-detail}
The general moments and link energies are those in \eqref{ch07:equation:background-moment-notation}, and $\mathcal D_{q,p}$ is the normalized defect in \eqref{ch07:equation:organic-background-defect}. Thus the parameters $q>0$, $p>0$, and $R>0$ have the same meaning as in Definition~\ref{ch07:definition:normalized-defect-detail}.
\end{definition}

\begin{proof}[Proof of Proposition~\ref{ch07:theorem:exact-general-moment}]
The identity $|A_C|^p=t^{-p}|A_\Sigma|^p$ yields
\begin{equation}\label{ch07:equation:exact-general-product-detail}
|r|^{-q}|A_C|^pdV_C
=t^{-q}t^{-p}|A_\Sigma|^p t^{n-1}dt\,d\sigma
=t^{n-q-p-1}|A_\Sigma|^pdt\,d\sigma .
\end{equation}
Thus
\begin{equation}\label{ch07:equation:exact-general-radial-computation}
I_{q,p}(C;R)=E_{\Sigma,p}\int_0^Rt^{n-q-p-1}dt.
\end{equation}
If $q<n-p$, then $n-q-p-1>-1$ and
\begin{equation}\label{ch07:equation:exact-general-subcritical-detail}
\mathcal D_{q,p}(C;R)
=R^{q+p-n}E_{\Sigma,p}\frac{R^{n-q-p}}{n-q-p}
=\frac{E_{\Sigma,p}}{n-q-p}.
\end{equation}
If $q=n-p$, then the radial power is $-1$ and
\begin{equation}\label{ch07:equation:exact-general-critical-detail}
I_{n-p,p}(C;\delta,R)=E_{\Sigma,p}\log(R/\delta).
\end{equation}
If $q>n-p$, then the truncated integral is
\begin{equation}\label{ch07:equation:exact-general-supercritical-detail}
I_{q,p}(C;\delta,R)
=\frac{E_{\Sigma,p}}{q+p-n}
\left(\delta^{n-q-p}-R^{n-q-p}\right),
\end{equation}
which tends to $+\infty$ as $\delta\downarrow0$. Hence $\mathcal D_{q,p}(C;R)=+\infty$, and $\delta^{q+p-n}I_{q,p}(C;\delta,R)\to E_{\Sigma,p}/(q+p-n)$. The critical relation is therefore $q=n-p$.
\end{proof}

\begin{proof}[Proof of Proposition~\ref{ch07:theorem:asymptotic-general-moment}]
We first set $\beta=\alpha\min\{1,p/2\}$. For $p\ge2$, local Lipschitz continuity of $x\mapsto x^{p/2}$ on bounded intervals yields
\begin{equation}\label{ch07:equation:asymptotic-power-p-large-detail}
|A_M|^p=r^{-p}(|A_\Sigma|^p+O(r^\alpha)).
\end{equation}
For $0<p<2$, use $\bigl||x|^{p/2}-|y|^{p/2}\bigr|\le|x-y|^{p/2}$ to obtain
\begin{equation}\label{ch07:equation:asymptotic-power-p-small-detail}
|A_M|^p=r^{-p}(|A_\Sigma|^p+O(r^{p\alpha/2})).
\end{equation}
In either case,
\begin{equation}\label{ch07:equation:asymptotic-general-product-detail}
|r|^{-q}|A_M|^pdV_M
=r^{n-q-p-1}(|A_\Sigma|^p+O(r^\beta))dr\,d\sigma .
\end{equation}
For $q<n-p$, integration of the leading term and the error yields
\begin{equation}\label{ch07:equation:asymptotic-general-defect-detail}
I_{q,p}(M;R)
=\frac{E_{\Sigma,p}}{n-q-p}R^{n-q-p}
+O(R^{n-q-p+\beta}),
\end{equation}
and multiplication by $R^{q+p-n}$ proves \eqref{ch07:equation:asymptotic-general-defect}. For $q=n-p$,
\begin{equation}\label{ch07:equation:asymptotic-general-log-detail}
I_{n-p,p}(M;\delta,R)
=E_{\Sigma,p}\log(R/\delta)+O(R^\beta-\delta^\beta).
\end{equation}
For $q>n-p$, put $\gamma=q+p-n>0$. Retaining the lower cutoff in \eqref{ch07:equation:asymptotic-general-product-detail} yields
\begin{equation}\label{ch07:equation:asymptotic-general-supercritical-local}
I_{q,p}(M;\delta,R)
=\frac{E_{\Sigma,p}}{\gamma}\delta^{-\gamma}+o(\delta^{-\gamma}).
\end{equation}
Indeed, the error is $O(\delta^{\beta-\gamma})+O(1)$ when $\beta\ne\gamma$, and $O(\log(R/\delta))$ when $\beta=\gamma$; both are $o(\delta^{-\gamma})$. Hence $\mathcal D_{q,p}(M;R)=+\infty$ and $\delta^{q+p-n}I_{q,p}(M;\delta,R)\to E_{\Sigma,p}/\gamma$.
\end{proof}

\begin{remark}
Engelstein--Spolaor--Velichkov use logarithmic epiperimetric quantities to derive regularity \cite{ch07:EngelsteinSpolaorVelichkov2019}. Edelen--Spolaor--Velichkov establish a symmetric log-epiperimetric inequality and a decay-growth estimate \cite{ch07:EdelenSpolaorVelichkov2024}. Our critical logarithm is different: it is exactly $E_\Sigma\log(R/\delta)$, and dividing by $\log(R/\delta)$ recovers $E_\Sigma$. This is a normalization statement, not an epiperimetric inequality.
\end{remark}

\begin{proof}[Proof of Theorem~\ref{ch07:theorem:two-ended-global-moment}]
For $R<S$, exact homogeneity yields
\begin{equation}\label{ch07:equation:two-ended-tail-detail}
I_{q,p}(C;R,S)=E_{\Sigma,p}\int_R^St^{n-q-p-1}dt.
\end{equation}
If $q>n-p$, then
\begin{equation}\label{ch07:equation:two-ended-convergent-tail-detail}
I_{q,p}(C;R,\infty)
=\frac{E_{\Sigma,p}}{q+p-n}R^{n-q-p}<\infty .
\end{equation}
If $q=n-p$, then
\begin{equation}\label{ch07:equation:two-ended-critical-tail-detail}
I_{n-p,p}(C;R,S)=E_{\Sigma,p}\log(S/R)\longrightarrow+\infty
\qquad(S\to\infty).
\end{equation}
If $q<n-p$, the tail diverges as a positive power of $S$. Near the vertex, convergence requires $q<n-p$, whereas convergence at infinity requires $q>n-p$. The two requirements cannot hold simultaneously, and hence every nonflat exact cone has infinite global weighted $L^p$ curvature.
\end{proof}

\begin{remark}
Ding's self-expanding solutions relate mean curvature flow to minimal cones \cite{ch07:Ding2020}. Simon's strictly stable cylindrical Liouville theorem yields rigidity on one side of a cone \cite{ch07:Simon2021}, and Edelen--Sz\'ekelyhidi extend that conclusion under their density hypothesis \cite{ch07:EdelenSzekelyhidi2024}. Our two-ended formula instead proves that nonzero global weighted curvature cannot be finite at both ends.
\end{remark}

\begin{proof}[Proof of Proposition~\ref{ch07:theorem:moment-trichotomy}]
Theorem~\ref{ch07:theorem:exact-general-moment} yields the exact radial identity
\[
I_{q,p}(C;R)=E_{\Sigma,p}\int_0^Rt^{n-q-p-1}dt.
\]
For $q<n-p$, evaluation of this integral and multiplication by $R^{q+p-n}$ yield
\[
\mathcal D_{q,p}(C;R)=\frac{E_{\Sigma,p}}{n-q-p}.
\]
At $q=n-p$, the truncated integral is $E_{\Sigma,p}\log(R/\delta)$, while for $q>n-p$ it equals
\[
\frac{E_{\Sigma,p}}{q+p-n}
\left(\delta^{n-q-p}-R^{n-q-p}\right),
\]
which diverges as $\delta\downarrow0$. These are the three asserted regimes. The final two-ended statement is precisely Theorem~\ref{ch07:theorem:two-ended-global-moment}: vertex finiteness requires $q<n-p$, tail finiteness requires $q>n-p$, and the two conditions are incompatible.
\end{proof}

\begin{example}\label{ch07:example:clifford-general-moment-detail}
For $C_{2m}$,
\begin{equation}\label{ch07:equation:clifford-general-radial-detail}
I_{q,p}(C_{2m};R)
=[2(m-1)]^{p/2}\operatorname{Vol}(\Sigma)\int_0^Rt^{2m-q-p-2}dt.
\end{equation}
Thus the critical relation is $q=2m-1-p$, and
\begin{equation}\label{ch07:equation:clifford-general-defect-detail}
\mathcal D_{q,p}(C_{2m};R)
=\frac{[2(m-1)]^{p/2}\operatorname{Vol}(\Sigma)}{2m-1-q-p},
\qquad q<2m-1-p.
\end{equation}
For $m=4$, the cone is stable with margin $1/4$, but every noncritical normalized value remains nonzero.
\end{example}

\medskip
The three regimes can be described by finite quantities before any limit is taken. For $0<\delta<R$ and an exact cone $C$, put
\[
I_{q,p}(C;\delta,R)
=\int_{C\cap(B_R\setminus B_\delta)}|x|^{-q}|A_C|^pdV_C .
\]
Polar coordinates yield the exact identity
\begin{equation}\label{ch07:equation:organic-truncated-moment-exact}
I_{q,p}(C;\delta,R)
=E_{\Sigma,p}\int_\delta^Rt^{n-q-p-1}dt .
\end{equation}
If $q\ne n-p$, evaluation of the integral yields
\begin{equation}\label{ch07:equation:organic-truncated-moment-noncritical}
I_{q,p}(C;\delta,R)
=\frac{E_{\Sigma,p}}{n-q-p}
\left(R^{n-q-p}-\delta^{n-q-p}\right),
\end{equation}
while at $q=n-p$,
\begin{equation}\label{ch07:equation:organic-truncated-moment-critical}
I_{n-p,p}(C;\delta,R)=E_{\Sigma,p}\log(R/\delta).
\end{equation}
The endpoint behavior is read directly from \eqref{ch07:equation:organic-truncated-moment-noncritical}: each regime is obtained by deciding which endpoint dominates.

\begin{proposition}\label{ch07:theorem:supercritical-link-recovery}
Assume the conic asymptotics \eqref{ch07:equation:main-asymptotic-assumption} in a neighborhood of the vertex, and let $\beta=\alpha\min\{1,p/2\}$. Fix $R>0$ sufficiently small. Then the following limits hold.
\begin{enumerate}
\item If $q<n-p$, then
\begin{equation}\label{ch07:equation:organic-subcritical-link-recovery}
\lim_{\rho\downarrow0}\mathcal D_{q,p}(M;\rho)
=\frac{E_{\Sigma,p}}{n-q-p}.
\end{equation}
\item If $q=n-p$, then
\begin{equation}\label{ch07:equation:organic-critical-link-recovery}
\lim_{\delta\downarrow0}
\frac{I_{n-p,p}(M;\delta,R)}{\log(R/\delta)}
=E_{\Sigma,p}.
\end{equation}
\item If $q>n-p$, then
\begin{equation}\label{ch07:equation:organic-supercritical-link-recovery}
\lim_{\delta\downarrow0}
\delta^{q+p-n}I_{q,p}(M;\delta,R)
=\frac{E_{\Sigma,p}}{q+p-n}.
\end{equation}
\end{enumerate}
In particular, the finite renormalized value vanishes if and only if $E_{\Sigma,p}=0$; for a smooth link this is equivalent to flatness of the model cone.
\end{proposition}
\begin{proof}
Our starting point is the product expansion established in Theorem~\ref{ch07:theorem:asymptotic-general-moment}:
\begin{equation}\label{ch07:equation:organic-moment-product-restart}
|r|^{-q}|A_M|^pdV_M
=r^{n-q-p-1}\bigl(|A_\Sigma(\omega)|^p+\eta(r,\omega)\bigr)dr\,d\sigma,
\end{equation}
where $|\eta(r,\omega)|\le Cr^\beta$ uniformly in $\omega$. To make the role of the zero set of $A_\Sigma$ in the derivation of $\beta$ explicit, write $a=|A_\Sigma|^2$ and $a_M=a+\eta_1$, with $\eta_1=O(r^\alpha)$. If $p\ge2$, the function $x\mapsto x^{p/2}$ is Lipschitz on the bounded interval containing $a$ and $a_M$ for all sufficiently small $r$; hence
\[
|a_M^{p/2}-a^{p/2}|\le C|a_M-a|=O(r^\alpha).
\]
If $0<p<2$, then $0<p/2<1$, and the H\"older inequality for powers yields
\[
|a_M^{p/2}-a^{p/2}|\le |a_M-a|^{p/2}=O(r^{p\alpha/2}).
\]
Both estimates hold at points where $a=0$, and hence no division by $|A_\Sigma|$ is involved.

For (1), integrate \eqref{ch07:equation:organic-moment-product-restart} from $0$ to $\rho$. Since $n-q-p-1>-1$, both the leading term and the error are integrable. Thus
\[
I_{q,p}(M;\rho)
=\frac{E_{\Sigma,p}}{n-q-p}\rho^{n-q-p}
+O(\rho^{n-q-p+\beta}).
\]
Multiplication by $\rho^{q+p-n}$ proves \eqref{ch07:equation:organic-subcritical-link-recovery}.

For (2), the radial exponent is $-1$. Integrating from $\delta$ to $R$ yields
\begin{equation}\label{ch07:equation:organic-critical-detailed-error}
\begin{aligned}
I_{n-p,p}(M;\delta,R)
&=E_{\Sigma,p}\int_\delta^Rr^{-1}dr
+\int_\Sigma\int_\delta^Rr^{-1}\eta(r,\omega)dr\,d\sigma\\
&=E_{\Sigma,p}\log(R/\delta)+O(R^\beta-\delta^\beta).
\end{aligned}
\end{equation}
The error is bounded uniformly in $\delta$ because $\beta>0$. Division by $\log(R/\delta)$ yields
\[
\frac{I_{n-p,p}(M;\delta,R)}{\log(R/\delta)}
=E_{\Sigma,p}+O\!\left(\frac1{\log(R/\delta)}\right),
\]
and hence \eqref{ch07:equation:organic-critical-link-recovery}.

For (3), we put $\gamma=q+p-n>0$, and hence $n-q-p=-\gamma$. Direct integration of the leading term yields
\begin{equation}\label{ch07:equation:organic-supercritical-leading}
E_{\Sigma,p}\int_\delta^Rr^{-\gamma-1}dr
=\frac{E_{\Sigma,p}}{\gamma}
\left(\delta^{-\gamma}-R^{-\gamma}\right).
\end{equation}
The error term satisfies
\begin{equation}\label{ch07:equation:organic-supercritical-error}
\left|\int_\Sigma\int_\delta^Rr^{-\gamma-1}\eta(r,\omega)dr\,d\sigma\right|
\le C\int_\delta^Rr^{\beta-\gamma-1}dr
=O(\delta^{\beta-\gamma}+R^{\beta-\gamma})
\end{equation}
when $\beta\ne\gamma$; if $\beta=\gamma$, the same integral is $O(\log(R/\delta))$. In either case,
\begin{equation}\label{ch07:equation:organic-supercritical-combined}
I_{q,p}(M;\delta,R)
=\frac{E_{\Sigma,p}}{\gamma}\delta^{-\gamma}
+o(\delta^{-\gamma}),
\end{equation}
because both $O(\delta^{\beta-\gamma})+O(1)$ and the exceptional logarithmic error are $o(\delta^{-\gamma})$. Multiplication by $\delta^\gamma$ yields
\[
\delta^\gamma I_{q,p}(M;\delta,R)-\frac{E_{\Sigma,p}}{\gamma}
=\begin{cases}
O(\delta^\beta)+O(\delta^\gamma),&\beta\ne\gamma,\\[3pt]
O\!\left(\delta^\gamma\log(R/\delta)\right),&\beta=\gamma .
\end{cases}
\]
Both error bounds tend to zero as $\delta\downarrow0$, which proves \eqref{ch07:equation:organic-supercritical-link-recovery}.

Finally, $E_{\Sigma,p}$ is the integral of the nonnegative continuous function $|A_\Sigma|^p$. It vanishes precisely when $A_\Sigma\equiv0$. Each connected component of a minimal cone with totally geodesic link is a hyperplane, and hence all three finite renormalized quantities detect the same flat/nonflat alternative.
\end{proof}

\begin{corollary}\label{ch07:corollary:organic-two-sided-supercritical}
Let $C$ be an exact nonflat cone. The endpoint formulas are as follows.
\begin{enumerate}
\item If $q>n-p$, then for every fixed $R>0$,
\begin{equation}\label{ch07:equation:organic-vertex-supercritical-exact}
\lim_{\delta\downarrow0}\delta^{q+p-n}I_{q,p}(C;\delta,R)
=\frac{E_{\Sigma,p}}{q+p-n},
\end{equation}
and the infinite tail is finite, with
\begin{equation}\label{ch07:equation:organic-infinite-tail-exact}
I_{q,p}(C;R,\infty)
=\frac{E_{\Sigma,p}}{q+p-n}R^{n-q-p}.
\end{equation}
\item If $q<n-p$, then for every fixed $S>0$,
\begin{equation}\label{ch07:equation:organic-infinity-subcritical-exact}
\lim_{T\to\infty}T^{q+p-n}I_{q,p}(C;S,T)
=\frac{E_{\Sigma,p}}{n-q-p}.
\end{equation}
\end{enumerate}
\end{corollary}
\begin{proof}
For (1), multiply \eqref{ch07:equation:organic-truncated-moment-noncritical} by $\delta^{q+p-n}$ and let $\delta\downarrow0$; the tail formula follows by letting the outer endpoint tend to infinity. For (2), apply the same identity on $(S,T)$ and multiply by $T^{q+p-n}$. Writing $\kappa=n-q-p>0$, this yields $\frac{E_{\Sigma,p}}{\kappa}(1-S^\kappa T^{-\kappa})\to\frac{E_{\Sigma,p}}{\kappa}$, since $S^\kappa T^{-\kappa}\to0$, while the leading term $T^\kappa$ cancels.
\end{proof}

\medskip
Suppose $0<R_1<R_2$ lie in the asymptotic neighborhood. At $q=n-p$,
\[
I_{n-p,p}(M;\delta,R_2)
=I_{n-p,p}(M;\delta,R_1)+I_{n-p,p}(M;R_1,R_2).
\]
The second term on the right is independent of $\delta$ and finite. Consequently,
\[
\frac{I_{n-p,p}(M;\delta,R_2)}{\log(R_2/\delta)}
-\frac{I_{n-p,p}(M;\delta,R_1)}{\log(R_1/\delta)}
\longrightarrow0 .
\]
Similarly, in the supercritical case the outer-scale terms satisfy
\[
\delta^{q+p-n}I_{q,p}(M;R_1,R_2)\longrightarrow0 .
\]
Thus the recovered link invariant is local at the vertex, not an artifact of the chosen $R$.

The same locality explains why the global two-ended divergence statement is not in conflict with finite renormalization. Finiteness of $I_{q,p}(C;\delta,R)$ for positive $\delta,R$ is a separate issue from convergence as $\delta\downarrow0$ or $R\to\infty$. At the vertex the unnormalized integral converges only for $q<n-p$; at infinity it converges only for $q>n-p$. The normalized limits retain link information even when the corresponding unnormalized integral is infinite.

\begin{proposition}\label{ch07:proposition:organic-forced-normalization}
Let $\delta,R$ be fixed with $0<\delta<R$. Under the dilation $M_\lambda=\lambda M$,
\begin{equation}\label{ch07:equation:organic-truncated-scaling}
I_{q,p}(M_\lambda;\lambda\delta,\lambda R)
=\lambda^{n-q-p}I_{q,p}(M;\delta,R).
\end{equation}
In particular, up to a nonzero multiplicative constant, the factors in Proposition~\ref{ch07:theorem:supercritical-link-recovery} are the unique powers of the varying scale that produce finite, nonzero, dilation-invariant link recovery whenever $E_{\Sigma,p}>0$.
\end{proposition}
\begin{proof}
For $x\in M$, write $x_\lambda=\lambda x$. Then
\[
|x_\lambda|^{-q}=\lambda^{-q}|x|^{-q},\qquad
|A_\lambda(x_\lambda)|^p=\lambda^{-p}|A(x)|^p,\qquad
dV_\lambda=\lambda^ndV_g .
\]
The product has factor $\lambda^{n-q-p}$. The truncated ball $(\lambda R,\lambda\delta)$ corresponds exactly to $(R,\delta)$ before dilation, proving \eqref{ch07:equation:organic-truncated-scaling}.

If a power $\rho^\kappa$ normalizes the subcritical integral $I_{q,p}(M;\rho)$, whose leading order is $\rho^{n-q-p}$, a finite nonzero limit requires $\kappa=q+p-n$. At the critical exponent, any positive power of $\log(R/\delta)$ other than the first power either annihilates the leading term or diverges. In the supercritical regime the leading order is $\delta^{n-q-p}$, and hence a finite nonzero limit after multiplication by $\delta^\kappa$ requires $\kappa=q+p-n$.
\end{proof}

\begin{example}\label{ch07:example:organic-original-weight-supercritical-comparison}
For $C_8$, one has $n=7$ and $\Sigma=S^3(1/\sqrt2)\times S^3(1/\sqrt2)$. Since $s_3=2\pi^2$, the link volume is $2^{-3}(2\pi^2)^2=\pi^4/2$, and $|A_\Sigma|^2=6$ yields $E_\Sigma=3\pi^4$. At $q=2,p=2$,
\[
I_2(C_8;\delta,R)=3\pi^4\int_\delta^Rt^2dt
=\pi^4(R^3-\delta^3).
\]
Hence $\mathcal D_2(C_8;R)=R^{-3}I_2(C_8;R)=\pi^4$ after $\delta\downarrow0$. At the critical exponent $q=5,p=2$,
\[
I_{5,2}(C_8;\delta,R)=3\pi^4\log(R/\delta).
\]
If instead $q=6,p=2$, then $q>n-2$ and
\[
I_{6,2}(C_8;\delta,R)
=3\pi^4\int_\delta^Rt^{-2}dt
=3\pi^4(\delta^{-1}-R^{-1}),
\]
and hence $\delta I_{6,2}(C_8;\delta,R)\to3\pi^4$, exactly the value predicted by $E_\Sigma/(q+2-n)=3\pi^4$.
\end{example}

The example displays the distinction among three statements that cannot be interchanged: $I_2(C_8;R)\to0$ as $R\downarrow0$, the scale-normalized $\mathcal D_2(C_8;R)$ remains $\pi^4$, and the critical or supercritical truncated integrals require logarithmic or power renormalization. The global $L^p$ criteria use each normalization with its own scaling law.

\medskip
The link energies for different $p$ are not unrelated constants. Set $V_\Sigma=\operatorname{Vol}(\Sigma)$ and $b=|A_\Sigma|$. If $0<p<s<\infty$, H\"older's inequality with exponents $s/p$ and $s/(s-p)$ yields
\begin{equation}\label{ch07:equation:organic-link-holder}
E_{\Sigma,p}=\int_\Sigma b^pd\sigma
\le V_\Sigma^{1-p/s}\left(\int_\Sigma b^sd\sigma\right)^{p/s}
=V_\Sigma^{1-p/s}E_{\Sigma,s}^{p/s}.
\end{equation}
Equivalently,
\begin{equation}\label{ch07:equation:organic-link-lp-monotone}
\left(\frac{E_{\Sigma,p}}{V_\Sigma}\right)^{1/p}
\le
\left(\frac{E_{\Sigma,s}}{V_\Sigma}\right)^{1/s}.
\end{equation}
Equality holds precisely when $b$ is constant on $\Sigma$. Clifford links satisfy this equality condition because $|A_\Sigma|^2=2(m-1)$ everywhere. Thus their general moment is also obtained directly from
\[
E_{\Sigma,p}=V_\Sigma\left(\frac{E_{\Sigma,2}}{V_\Sigma}\right)^{p/2}
=V_\Sigma[2(m-1)]^{p/2},
\]
which agrees with the principal-curvature computation.

\begin{proposition}\label{ch07:proposition:organic-log-convex-q}
Fix $p,\delta,R$ with $0<\delta<R$. The function
\[
q\longmapsto I_{q,p}(M;\delta,R)
\]
is logarithmically convex wherever it is finite. More precisely, if $q_\theta=(1-\theta)q_0+\theta q_1$ and $0<\theta<1$, then
\begin{equation}\label{ch07:equation:organic-q-log-convex}
I_{q_\theta,p}(M;\delta,R)
\le I_{q_0,p}(M;\delta,R)^{1-\theta}
I_{q_1,p}(M;\delta,R)^\theta .
\end{equation}
The same inequality holds after multiplying by the fixed normalization $R^{q+p-n}$ or $\delta^{q+p-n}$.
\end{proposition}
\begin{proof}
On the annulus, define the finite measure $d\mu=|A|^pdV_g$. Then
\[
I_{q,p}(M;\delta,R)=\int e^{-q\log|r|}d\mu .
\]
Since $q_\theta=(1-\theta)q_0+\theta q_1$, H\"older's inequality with exponents $1/(1-\theta)$ and $1/\theta$ yields
\[
\int e^{-(1-\theta)q_0\log|r|}e^{-\theta q_1\log|r|}d\mu
\le\left(\int e^{-q_0\log|r|}d\mu\right)^{1-\theta}
\left(\int e^{-q_1\log|r|}d\mu\right)^\theta .
\]
This is \eqref{ch07:equation:organic-q-log-convex}. The normalizing factor $R^{q+p-n}$ is exponential affine in $q$, and its value at $q_\theta$ is the product of the corresponding factors at $q_0,q_1$ raised to $1-\theta,\theta$. The same argument applies to the power of $\delta$.
\end{proof}

For an exact cone, this abstract inequality can be checked explicitly. Fix $\delta,R$ and write $L=\log(R/\delta)$. At the critical exponent $q=n-p$, $I=E_{\Sigma,p}L$. Away from criticality, \eqref{ch07:equation:organic-truncated-moment-noncritical} is a difference of exponential functions in $q$, whose logarithmic convexity is consistent with the general H\"older argument. This provides a second, independent verification of the single critical relation $q=n-p$.

The radial exponent itself follows from three separate homogeneities: curvature contributes $-p$, the radial weight contributes $-q$, and the volume form contributes $n-1$ before integration in $t$. Therefore the one-dimensional measure has power
\[
(-p)+(-q)+(n-1)=n-q-p-1 .
\]
The normalization by $R^{q+p-n}$ exactly cancels the integral's leading power $R^{n-q-p}$. These two bookkeeping steps derive both the critical relation $q=n-p$ and the form of $\mathcal D_{q,p}$ directly from homogeneity.

\medskip
The same normalization applies to the tail of an asymptotically conical end. For $r\ge R_0$, assume that there are $\Sigma$ and $\alpha>0$ such that
\begin{equation}\label{ch07:equation:organic-infinity-asymptotic-assumption}
|A_M|^2(r,\omega)=r^{-2}\bigl(|A_\Sigma(\omega)|^2+O(r^{-\alpha})\bigr),
\qquad
dV_M=r^{n-1}(1+O(r^{-\alpha}))dr\,d\sigma .
\end{equation}
As at the vertex, set $\beta=\alpha\min\{1,p/2\}$ for every $p>0$. The power estimates now use boundedness of $a_M=|A_\Sigma|^2+O(r^{-\alpha})$ for $r\ge R_0$, and yield
\begin{equation}\label{ch07:equation:organic-infinity-product}
|r|^{-q}|A_M|^pdV_M
=r^{n-q-p-1}\bigl(|A_\Sigma|^p+O(r^{-\beta})\bigr)dr\,d\sigma .
\end{equation}
The only change from the vertex calculation is that the error decreases, rather than increases, with the radial parameter.

\begin{theorem}\label{ch07:theorem:organic-infinity-tail-trichotomy}
Assume \eqref{ch07:equation:organic-infinity-asymptotic-assumption} and let $R\ge R_0$ be fixed. Then the tail integrals have the following behavior.
\begin{enumerate}
\item If $q>n-p$, then
\begin{equation}\label{ch07:equation:organic-tail-convergent-expansion}
I_{q,p}(M;R,\infty)
=\frac{E_{\Sigma,p}}{q+p-n}R^{n-q-p}
+O(R^{n-q-p-\beta}).
\end{equation}
\item If $q=n-p$, then
\begin{equation}\label{ch07:equation:organic-tail-critical-expansion}
I_{n-p,p}(M;R,S)
=E_{\Sigma,p}\log(S/R)+O(1),
\qquad S>R .
\end{equation}
The complete tail is finite if and only if $E_{\Sigma,p}=0$, in which case it is $O(R^{-\beta})$.
\item If $q<n-p$ and $E_{\Sigma,p}>0$, then
\begin{equation}\label{ch07:equation:organic-tail-divergent-expansion}
I_{q,p}(M;R,S)
=\frac{E_{\Sigma,p}}{n-q-p}S^{n-q-p}
+o(S^{n-q-p}),
\end{equation}
where the error is $O(S^{n-q-p-\beta})+O(1)$ if $n-q-p\ne\beta$, and $O(\log(S/R))+O(1)$ if $n-q-p=\beta$. Consequently
\begin{equation}\label{ch07:equation:organic-tail-subcritical-recovery}
\lim_{S\to\infty}S^{q+p-n}I_{q,p}(M;R,S)
=\frac{E_{\Sigma,p}}{n-q-p}.
\end{equation}
\end{enumerate}
\end{theorem}
\begin{proof}
With this identity at our disposal, we integrate \eqref{ch07:equation:organic-infinity-product} from $R$ to $S$ and put $\gamma=q+p-n$.

In case (1), $\gamma>0$. The leading integral is
\[
E_{\Sigma,p}\int_R^Sr^{-\gamma-1}dr
=\frac{E_{\Sigma,p}}{\gamma}(R^{-\gamma}-S^{-\gamma}).
\]
The error is bounded by a constant times $\int_R^Sr^{-\gamma-\beta-1}dr$, which converges as $S\to\infty$ and is $O(R^{-\gamma-\beta})$. Letting $S\to\infty$ proves \eqref{ch07:equation:organic-tail-convergent-expansion}.

In case (2), $\gamma=0$. The leading integral is $E_{\Sigma,p}\log(S/R)$, while the error is bounded by
\[
C\int_R^Sr^{-\beta-1}dr
=\frac C\beta(R^{-\beta}-S^{-\beta})=O(1).
\]
This yields \eqref{ch07:equation:organic-tail-critical-expansion}. If $E_{\Sigma,p}>0$, the tail diverges logarithmically. If $E_{\Sigma,p}=0$, only the error remains, and letting $S\to\infty$ yields the bound $O(R^{-\beta})$.

In case (3), define $\kappa=n-q-p>0$. The leading integral is
\[
E_{\Sigma,p}\int_R^Sr^{\kappa-1}dr
=\frac{E_{\Sigma,p}}{\kappa}(S^\kappa-R^\kappa).
\]
The error is $O(S^{\kappa-\beta})+O(R^{\kappa-\beta})$ when $\kappa\ne\beta$, and is $O(\log(S/R))$ when $\kappa=\beta$. In either situation it is $o(S^\kappa)$, while the $R$-terms are independent of $S$. Hence \eqref{ch07:equation:organic-tail-divergent-expansion} holds. Multiplication by $S^{-\kappa}=S^{q+p-n}$ proves \eqref{ch07:equation:organic-tail-subcritical-recovery}.
\end{proof}

\begin{corollary}\label{ch07:corollary:organic-two-ended-asymptotic}
Suppose that an asymptotically conical end has $E_{\Sigma,p}>0$. Its unnormalized tail $I_{q,p}(M;R,\infty)$ is finite exactly in the supercritical regime $q>n-p$. If the same hypersurface also has a conical vertex with nonzero link moment, finiteness at that vertex requires $q<n-p$. Thus no single $(q,p)$ makes the unnormalized integral finite across both a nonflat conical vertex and a nonflat conical end.
\end{corollary}
\begin{proof}
The tail statement is Theorem~\ref{ch07:theorem:organic-infinity-tail-trichotomy}. At a vertex, Proposition~\ref{ch07:theorem:supercritical-link-recovery} shows that convergence requires $q<n-p$, with logarithmic divergence at $q=n-p$ and power divergence for $q>n-p$. The two conditions are complementary. A nonzero link moment supplies the nonzero leading coefficient in both divergence arguments.
\end{proof}

The result remains consistent with the flat-link case. If $E_{\Sigma,p}=0$, the leading homogeneous term is absent and the tail behavior is governed by the decaying error. In particular, at $q=n-p$ the tail is $O(R^{-\beta})$, while the critical vertex integral has rate $O(R^\beta)$ by the product expansion \eqref{ch07:equation:organic-moment-product-restart}. The two formulas use the same error exponent but opposite radial limits.

At an exact cone, \eqref{ch07:equation:organic-tail-convergent-expansion} reduces to the previously proved identity
\[
I_{q,p}(C;R,\infty)=\frac{E_{\Sigma,p}}{q+p-n}R^{n-q-p},
\qquad q>n-p .
\]
The asymptotic theorem therefore adds a precise estimate of the perturbation error rather than merely asserting convergence. Likewise, \eqref{ch07:equation:organic-tail-subcritical-recovery} is the infinity counterpart of the finite link recovery at a subcritical vertex: the outer scale replaces the inner scale, and the same link energy appears after normalization.

\medskip
For blowup sequences it is useful to separate convergence at a fixed positive scale from the singular limit. Let $\{M_j\}$ be a family satisfying the conic asymptotics with links $\Sigma_j$, a common $\alpha>0$, and a uniform error constant. More precisely, assume
\begin{equation}\label{ch07:equation:organic-uniform-family-asymptotics}
|A_{M_j}|^2=r^{-2}(|A_{\Sigma_j}|^2+\eta_{1,j}),
\qquad
dV_{M_j}=r^{n-1}(1+\eta_{2,j})dr\,d\sigma_j,
\end{equation}
where $|\eta_{1,j}|+|\eta_{2,j}|\le Cr^\alpha$ with $C$ independent of $j$. The measures $d\sigma_j$ are the link volume forms, and we assume that $E_{\Sigma_j,p}$ converges to a finite number $E_{\infty,p}$.

At fixed $0<\delta<R$, suppose additionally that
\begin{equation}\label{ch07:equation:organic-fixed-annulus-convergence}
|r|^{-q}|A_{M_j}|^pdV_{M_j}
\longrightarrow
|r|^{-q}|A_{M_\infty}|^pdV_{M_\infty}
\end{equation}
in $L^1$ on the corresponding fixed annulus. Then $I_{q,p}(M_j;\delta,R)$ converges to $I_{q,p}(M_\infty;\delta,R)$. The singular limits require only the uniform error bound and fixed-annulus convergence.

\begin{proposition}\label{ch07:proposition:organic-uniform-family-limits}
Under the uniform assumptions above, and with $\beta=\alpha\min\{1,p/2\}$,
\begin{equation}\label{ch07:equation:organic-family-subcritical}
\lim_{j\to\infty}\lim_{\rho\downarrow0}\mathcal D_{q,p}(M_j;\rho)
=\frac{E_{\infty,p}}{n-q-p}
\qquad(q<n-p),
\end{equation}
\begin{equation}\label{ch07:equation:organic-family-critical}
\lim_{j\to\infty}\lim_{\delta\downarrow0}
\frac{I_{n-p,p}(M_j;\delta,R)}{\log(R/\delta)}
=E_{\infty,p},
\end{equation}
and
\begin{equation}\label{ch07:equation:organic-family-supercritical}
\lim_{j\to\infty}\lim_{\delta\downarrow0}
\delta^{q+p-n}I_{q,p}(M_j;\delta,R)
=\frac{E_{\infty,p}}{q+p-n}
\qquad(q>n-p).
\end{equation}
The inner limits are evaluated for each fixed $j$; no interchange of the two limits is asserted without the uniform error hypothesis.
\end{proposition}
\begin{proof}
The uniform pointwise errors imply the same product expansion as in Proposition~\ref{ch07:theorem:supercritical-link-recovery}, with $\eta_j$ bounded by $C'r^\beta$ independently of $j$. In the subcritical case,
\begin{equation}\label{ch07:equation:organic-family-subcritical-error}
\left|\mathcal D_{q,p}(M_j;\rho)-\frac{E_{\Sigma_j,p}}{n-q-p}\right|
\le C''\rho^\beta .
\end{equation}
Take $j\to\infty$ on the right-hand side after taking $\rho\downarrow0$. Since $E_{\Sigma_j,p}\to E_{\infty,p}$, \eqref{ch07:equation:organic-family-subcritical} follows.

At the critical exponent, the uniform expansion yields
\[
\left|\frac{I_{n-p,p}(M_j;\delta,R)}{\log(R/\delta)}
-E_{\Sigma_j,p}\right|
\le\frac{C(R)}{\log(R/\delta)} .
\]
The right-hand side is independent of $j$ and tends to zero as $\delta\downarrow0$. Hence the inner limit equals $E_{\Sigma_j,p}$ for every $j$, and letting $j\to\infty$ proves \eqref{ch07:equation:organic-family-critical}.

In the supercritical case, write $\gamma=q+p-n>0$. The proof of Proposition~\ref{ch07:theorem:supercritical-link-recovery} yields the uniform estimate
\[
\left|\delta^\gamma I_{q,p}(M_j;\delta,R)
-\frac{E_{\Sigma_j,p}}{\gamma}\right|
\le C(R)(\delta^\beta+\delta^\gamma)
\]
when $\beta\ne\gamma$. If $\beta=\gamma$, the right-hand side is replaced by $C(R)(\delta^\gamma\log(R/\delta)+\delta^\gamma)$, which still tends to zero. Taking the inner limit and then $j\to\infty$ proves \eqref{ch07:equation:organic-family-supercritical}.
\end{proof}

The proposition isolates the role of the two analytic inputs \eqref{ch07:equation:organic-uniform-family-asymptotics} and \eqref{ch07:equation:organic-fixed-annulus-convergence}. A separate compactness theorem would be needed to obtain them for a particular family. Once they are available, the normalized defect yields the precise conclusion: the link energy is continuous under the three renormalizations, including the supercritical one where every unnormalized integral diverges.

For a constant sequence $M_j=C$, the statements reduce to the exact-cone formulas. For a family with fixed link $\Sigma_j=\Sigma$ but varying higher-order perturbations, $E_{\infty,p}=E_{\Sigma,p}$ even if the fixed-annulus hypersurfaces differ substantially. This illustrates that the renormalized invariant is determined by the leading link and is insensitive to uniformly controlled lower-order terms.

\medskip
For $k\in\mathbb Z$, let
\[
A_k=B_{2^{k+1}}\setminus B_{2^k},
\qquad J_{q,p}(M;k)=I_{q,p}(M;2^k,2^{k+1}),
\]
and put $\kappa=n-q-p$. On an exact cone,
\begin{equation}\label{ch07:equation:organic-dyadic-exact-one}
J_{q,p}(C;k)
=E_{\Sigma,p}\int_{2^k}^{2^{k+1}}t^{\kappa-1}dt .
\end{equation}
If $\kappa\ne0$, define
\begin{equation}\label{ch07:equation:organic-dyadic-phi}
\Phi(\kappa)=\frac{2^\kappa-1}{\kappa}>0 .
\end{equation}
Then
\begin{equation}\label{ch07:equation:organic-dyadic-exact-two}
J_{q,p}(C;k)
=E_{\Sigma,p}\frac{2^{(k+1)\kappa}-2^{k\kappa}}{\kappa}
=E_{\Sigma,p}\Phi(\kappa)2^{k\kappa}.
\end{equation}
At $\kappa=0$, the same computation yields
\begin{equation}\label{ch07:equation:organic-dyadic-critical-one}
J_{n-p,p}(C;k)=E_{\Sigma,p}\log2 .
\end{equation}
Thus the critical case has equal energy on every dyadic annulus, while the noncritical cases form geometric series. This is a discrete version of the radial trichotomy and makes the two endpoint conditions visible without differentiating an auxiliary function.

\begin{theorem}\label{ch07:theorem:organic-dyadic-summation}
The following summation formulas hold.
\begin{enumerate}
\item On an exact cone, the vertex and tail limits are respectively
\begin{equation}\label{ch07:equation:organic-dyadic-vertex-exact}
\sum_{k=-\infty}^{-1}J_{q,p}(C;k)
=\frac{E_{\Sigma,p}}{\kappa}
\qquad(\kappa>0),
\end{equation}
\begin{equation}\label{ch07:equation:organic-dyadic-tail-exact}
\sum_{k=0}^{\infty}J_{q,p}(C;k)
=-\frac{E_{\Sigma,p}}{\kappa}
\qquad(\kappa<0).
\end{equation}
At $\kappa=0$, every sum over $N$ consecutive annuli equals $NE_{\Sigma,p}\log2$.
\item Assume the vertex asymptotics \eqref{ch07:equation:main-asymptotic-assumption}. If $\kappa>0$, then
\begin{equation}\label{ch07:equation:organic-dyadic-vertex-error}
J_{q,p}(M;k)
=E_{\Sigma,p}\Phi(\kappa)2^{k\kappa}
+O(2^{k(\kappa+\beta)}),
\end{equation}
and the error series $\sum_{k\le-1}2^{k(\kappa+\beta)}$ converges. If $\kappa=0$, then
\begin{equation}\label{ch07:equation:organic-dyadic-vertex-critical-error}
J_{n-p,p}(M;k)=E_{\Sigma,p}\log2+O(2^{k\beta}),
\end{equation}
and hence the sum over $-N\le k\le-1$ is $NE_{\Sigma,p}\log2+O(1)$.
\item Assume the infinity asymptotics \eqref{ch07:equation:organic-infinity-asymptotic-assumption}. If $\kappa<0$, then
\begin{equation}\label{ch07:equation:organic-dyadic-tail-error}
J_{q,p}(M;k)
=E_{\Sigma,p}\Phi(\kappa)2^{k\kappa}
+O(2^{k(\kappa-\beta)}),
\end{equation}
and the error series $\sum_{k\ge0}2^{k(\kappa-\beta)}$ converges. If $\kappa=0$, then
\begin{equation}\label{ch07:equation:organic-dyadic-tail-critical-error}
J_{n-p,p}(M;k)=E_{\Sigma,p}\log2+O(2^{-k\beta}),
\end{equation}
and hence the sum over $0\le k\le N-1$ is $NE_{\Sigma,p}\log2+O(1)$.
\end{enumerate}
\end{theorem}
\begin{proof}
For (1), if $\kappa>0$, the geometric-series formula yields
\[
\sum_{k=-\infty}^{-1}2^{k\kappa}
=2^{-\kappa}+2^{-2\kappa}+\cdots
=\frac{2^{-\kappa}}{1-2^{-\kappa}}
=\frac1{2^\kappa-1}.
\]
Multiplication by $E_{\Sigma,p}\Phi(\kappa)$ yields
\[
E_{\Sigma,p}\frac{2^\kappa-1}{\kappa}\frac1{2^\kappa-1}
=\frac{E_{\Sigma,p}}{\kappa}.
\]
If $\kappa<0$, then $|2^\kappa|<1$, and
\[
\sum_{k=0}^{\infty}2^{k\kappa}=\frac1{1-2^\kappa}.
\]
Therefore
\[
E_{\Sigma,p}\frac{2^\kappa-1}{\kappa}\frac1{1-2^\kappa}
=-\frac{E_{\Sigma,p}}{\kappa}.
\]
The critical statement is immediate from \eqref{ch07:equation:organic-dyadic-critical-one}.

For (2), the vertex product expansion is
\[
|r|^{-q}|A_M|^pdV_M
=r^{\kappa-1}(|A_\Sigma|^p+O(r^\beta))dr\,d\sigma .
\]
Integrating the leading term over $(2^k,2^{k+1})$ yields $E_{\Sigma,p}\Phi(\kappa)2^{k\kappa}$ for $\kappa\ne0$ and $E_{\Sigma,p}\log2$ for $\kappa=0$. The error is bounded by
\[
C\int_{2^k}^{2^{k+1}}r^{\kappa+\beta-1}dr
=O(2^{k(\kappa+\beta)}),
\]
with a constant independent of $k\le-1$. If $\kappa>0$, then $\kappa+\beta>0$, and hence the negative-index error series is geometric and convergent. If $\kappa=0$, the error is $O(2^{k\beta})$, which is also summable over $k\le-1$. Summing the leading critical term over $N$ annuli proves the stated $N\log2+O(1)$ formula.

For (3), the infinity product expansion has error $O(r^{-\beta})$, and hence the annular error is bounded by
\[
C\int_{2^k}^{2^{k+1}}r^{\kappa-\beta-1}dr
=O(2^{k(\kappa-\beta)}).
\]
If $\kappa<0$, then $\kappa-\beta<0$, and hence the positive-index error series converges. At $\kappa=0$, the error is $O(2^{-k\beta})$, again summable over $k\ge0$. The critical sum follows exactly as at the vertex.
\end{proof}

The dyadic formulation also recovers the supercritical normalization without evaluating an improper integral. Suppose $\kappa<0$ and consider the vertex annuli $-N\le k\le-1$. The geometric sum is
\begin{equation}\label{ch07:equation:organic-dyadic-supercritical-finite-sum}
\sum_{k=-N}^{-1}2^{k\kappa}
=\frac{1-2^{-N\kappa}}{2^\kappa-1}.
\end{equation}
Since $\delta=2^{-N}$, we have $\delta^{-\kappa}=2^{N\kappa}$, and therefore
\begin{equation}\label{ch07:equation:organic-dyadic-supercritical-normalized-sum}
2^{N\kappa}\sum_{k=-N}^{-1}2^{k\kappa}
=\frac{2^{N\kappa}-1}{2^\kappa-1}
\longrightarrow-\frac1{2^\kappa-1}.
\end{equation}
Multiplication by $E_{\Sigma,p}\Phi(\kappa)$ yields the limit $-E_{\Sigma,p}/\kappa=E_{\Sigma,p}/(q+p-n)$, exactly as in Proposition~\ref{ch07:theorem:supercritical-link-recovery}. The same uniform $O(r^\beta)$ bound controls the perturbation errors and extends the discrete argument from exact cones to the stated asymptotic class.

At infinity, when $\kappa>0$ and $S=2^N$, the corresponding normalization is $S^{q+p-n}=2^{-N\kappa}$. The partial geometric sum satisfies
\[
2^{-N\kappa}\sum_{k=0}^{N-1}2^{k\kappa}
=2^{-N\kappa}\frac{2^{N\kappa}-1}{2^\kappa-1}
=\frac{1-2^{-N\kappa}}{2^\kappa-1}
\longrightarrow\frac1{2^\kappa-1},
\]
and multiplication by $E_{\Sigma,p}\Phi(\kappa)$ yields $E_{\Sigma,p}/\kappa$. This is the discrete counterpart of \eqref{ch07:equation:organic-tail-subcritical-recovery}.

For arbitrary integers $K<L$, the finite exact-cone sum can also be written in closed form:
\begin{equation}\label{ch07:equation:organic-dyadic-arbitrary-endpoints}
I_{q,p}(C;2^K,2^L)
=E_{\Sigma,p}\Phi(\kappa)2^{K\kappa}
\frac{2^{(L-K)\kappa}-1}{2^\kappa-1}
\qquad(\kappa\ne0).
\end{equation}
Since $\Phi(\kappa)=(2^\kappa-1)/\kappa$, the right-hand side is
\[
\frac{E_{\Sigma,p}}{\kappa}\left(2^{L\kappa}-2^{K\kappa}\right),
\]
which is exactly \eqref{ch07:equation:organic-truncated-moment-noncritical}. At $\kappa=0$, the corresponding identity is simply
\begin{equation}\label{ch07:equation:organic-dyadic-arbitrary-critical}
I_{n-p,p}(C;2^K,2^L)=(L-K)E_{\Sigma,p}\log2 .
\end{equation}
Thus the discrete and continuous calculations agree before any limits are taken, rather than only in the endpoint limits.

The flat-link error rates have a useful dyadic interpretation as well. At the critical exponent, suppose $E_{\Sigma,p}=0$. Then only the perturbation term remains. At the vertex, if $R=2^L$ with $L\in\mathbb Z$, summing \eqref{ch07:equation:organic-dyadic-vertex-critical-error} over $k<L$ yields
\begin{equation}\label{ch07:equation:organic-dyadic-flat-vertex-rate}
I_{n-p,p}(M;R)
\le C\sum_{k=-\infty}^{L-1}2^{k\beta}
=\frac{C}{2^\beta-1}R^\beta .
\end{equation}
This is precisely the $O(R^\beta)$ rate obtained by integrating the critical product expansion \eqref{ch07:equation:organic-moment-product-restart}. At infinity, the analogous flat-link tail satisfies
\begin{equation}\label{ch07:equation:organic-dyadic-flat-tail-rate}
I_{n-p,p}(M;R,\infty)
\le C\sum_{k=L}^{\infty}2^{-k\beta}
=\frac{C}{1-2^{-\beta}}R^{-\beta},
\qquad R=2^L .
\end{equation}
The two geometric series explain why the error is summable at either end and why the outer scale appears with opposite powers. Noninteger $R$ follows by enclosing it between consecutive dyadic scales and adjusting the constants.

\begin{example}\label{ch07:example:organic-c8-dyadic}
For $q=2,p=2$, one has $\kappa=3$, $E_\Sigma=3\pi^4$, and $\Phi(3)=7/3$. Hence
\begin{equation}\label{ch07:equation:organic-c8-dyadic-q2}
J_{2,2}(C_8;k)=7\pi^4\,2^{3k}.
\end{equation}
Summing over $-N\le k\le-1$ yields
\[
I_2(C_8;2^{-N},1)
=7\pi^4\frac{2^{-3N}(2^{3N}-1)}{2^3-1}
=\pi^4(1-2^{-3N}),
\]
which agrees with $I_2(C_8;\delta,1)=\pi^4(1-\delta^3)$ for $\delta=2^{-N}$. At $q=5,p=2$, $\kappa=0$, and every annulus has energy $3\pi^4\log2$. At $q=6,p=2$, $\kappa=-1$ and $\Phi(-1)=1/2$; consequently,
\[
J_{6,2}(C_8;k)=\frac{3\pi^4}{2}2^{-k}.
\]
These three families provide a direct numerical check of the geometric, logarithmic, and supercritical summations.
\end{example}

The annular decomposition is used only as a summation device. It does not require a pointwise curvature decay estimate, an annular Poincar\'e inequality, or Euclidean volume growth on an arbitrary stable hypersurface. All growth information comes from the exact or asymptotic product formula for $|r|^{-q}|A|^pdV_g$.

\subsection{The two model weights}\label{ch07:section:two-weights}
We now specialize the general renormalization to the original weight and to the critical weight, since their unnormalized behavior is different.
\begin{proof}[Proof of Corollary~\ref{ch07:corollary:two-model-weights}]
Set $q=2$ in \eqref{ch07:equation:main-asymptotic-defect}. Then $n-q-2=n-4$, and \eqref{ch07:equation:main-q2-limit} follows. The unnormalized estimate
\begin{equation}\label{ch07:equation:q2-unnormalized}
I_2(M;R)=\frac{E_\Sigma}{n-4}R^{n-4}+O(R^{n-4+\alpha})
\end{equation}
shows that $I_2(M;R)\to0$ whenever $E_\Sigma$ is finite. This tendency is compatible with $E_\Sigma>0$. At $q=n-2$, a nonflat link would force $I_{n-2}$ to diverge logarithmically, and hence finiteness requires $E_\Sigma=0$.
\end{proof}

\begin{remark}
The normalized defect $\mathcal D_q$ separates three radial regimes: subcritical weights preserve a finite link-curvature ratio, the critical weight requires logarithmic renormalization, and supercritical weights diverge by a power. The exact-cone calculation and the $C^{2,\alpha}$ asymptotic estimate use the same exponent $n-q-3$, and hence the conclusion passes from the model to its perturbations. In particular, $\mathcal D_2$ retains information lost by the unnormalized integral, while $I_{n-2}$ explains the flatness enforced by the critical small-energy hypothesis.
\end{remark}

The exact formula \eqref{ch07:equation:q2-unnormalized} is the obstruction to using an unnormalized small integral as a flatness criterion. The normalized defect $\mathcal D_2$ retains the link invariant. At the critical exponent, the Bellettini condition is stronger than a small integral: even finiteness already selects a flat exact cone \cite{ch10:Bellettini2025}.

\section{Conical Singularities and Clifford Models}\label{ch07:section:dichotomy-weighted-regularity-n-ge7}
Clifford cones make the general dichotomy explicit: density governs flat removability, while link calculations separate stability from normalized curvature smallness.

\subsection{Preliminary analysis of Simons cones}\label{ch07:subsection:highdim-prelim-def-lem}
Here, we test the weighted formulas against Clifford cones. Let $C_{2m}=\{|u|=|v|\}\subset\mathbb R^m\times\mathbb R^m$ and $n=2m-1$. Its link is
\begin{equation}\label{ch07:equation:simons-cone-recall}
\Sigma=S^{m-1}(1/\sqrt2)\times S^{m-1}(1/\sqrt2).
\end{equation}
We take $m\ge2$ in the algebraic computations and $m\ge4$ for the standard area-minimizing Simons cone.

\begin{lemma}\label{ch07:lemma:simons-cone-curvature-stability}
With the above notation,
\begin{equation}\label{ch07:equation:simons-cone-curvature-scaling}
|A_\Sigma|^2=2(m-1),
\qquad
|A_C|^2(t\omega)=\frac{2(m-1)}{t^2}.
\end{equation}
Moreover,
\begin{equation}\label{ch07:equation:simons-cone-stability-margin}
\mu_1(-\Delta_\Sigma-|A_\Sigma|^2)+\frac{(n-2)^2}{4}
=\frac{(2m-3)^2}{4}-2(m-1).
\end{equation}
Thus the punctured cone is stable for $m\ge4$ and unstable for $m=2,3$. For $m=4$, the stability margin is $1/4$.
\end{lemma}
\begin{proof}
At $(u,v)\in\Sigma$, a unit normal in the ambient sphere is $(u,-v)$. Differentiating it in directions tangent to the two sphere factors yields principal curvatures $+1$ and $-1$, each with multiplicity $m-1$. This proves the link curvature; homogeneity yields the cone curvature.

The constant angular function minimizes the Rayleigh quotient because $-\Delta_\Sigma\ge0$. Hence
\begin{equation}\label{ch07:equation:simons-cone-mu-one}
\mu_1(-\Delta_\Sigma-|A_\Sigma|^2)=-2(m-1).
\end{equation}
Since $n-2=2m-3$, substitution yields \eqref{ch07:equation:simons-cone-stability-margin}. Lemma~\ref{ch07:lemma:stable-minimal-cone-lowdim-classification} reduces stability to nonnegativity of this margin. It is nonnegative precisely when
\begin{equation}\label{ch07:equation:simons-stability-polynomial}
4m^2-20m+17\ge0,
\end{equation}
whose integer solutions with $m\ge2$ are $m\ge4$. At $m=4$, the margin is $25/4-6=1/4$. The area-minimizing property for $m\ge4$ is a separate input established by calibration \cite{ch07:Davini2004}.
\end{proof}

\begin{remark}
Simons' stability classification supplies the quadratic-form obstruction \cite{ch08:Simons1968}, and Davini's calibration establishes area minimization \cite{ch07:Davini2004}. Stability does not force $\mathcal D_q$ to vanish: the Simons cone has positive stability margin $1/4$ but nonzero normalized defect. The two measurements respond to different second-order information.
\end{remark}

\begin{lemma}\label{ch07:lemma:simons-cone-distance-comparison}
On the metric completion of any minimal cone with compact smooth embedded connected link $\Sigma$, there is $c_0>0$ such that
\begin{equation}\label{ch07:equation:cone-bilipschitz-distance}
c_0D((r,\omega),(s,\eta))\le |r\omega-s\eta|\le D((r,\omega),(s,\eta)),
\end{equation}
where $D$ is the metric-cone distance. The same inequalities hold as infima on the punctured cone.
\end{lemma}
\begin{proof}
Let $\alpha=d_{S^n}(\omega,\eta)$ and $\theta=d_\Sigma(\omega,\eta)$. Compact smooth embeddedness yields $c\in(0,1]$ with
\begin{equation}\label{ch07:equation:cone-link-distance-comparison}
c\theta\le\alpha\le\theta.
\end{equation}
The metric-cone and Euclidean distances satisfy
\begin{equation}\label{ch07:equation:cone-two-distance-formulas}
D^2=r^2+s^2-2rs\cos(\min\{\theta,\pi\}),
\qquad
\rho^2=r^2+s^2-2rs\cos\alpha.
\end{equation}
If $\theta\le\pi$, then $\alpha\le\theta$ implies $\rho\le D$. Also $\alpha\ge c\theta$ and $1-\cos(c\theta)\ge c^2(1-\cos\theta)$, because $\sin(cu)\ge c\sin u$ for $0\le u\le\pi/2$. Consequently,
\begin{equation}\label{ch07:equation:cone-rho-lower-small-angle}
\rho^2\ge c^2D^2+(1-c^2)(r-s)^2
+2rs\big[(1-\cos(c\theta))-c^2(1-\cos\theta)\big]\ge c^2D^2.
\end{equation}
If $\theta>\pi$, then $D=r+s$ and $\alpha\ge c\pi$. Put $K_c=1-\cos(c\pi)\in(0,2]$. Since $1-\cos\alpha\ge K_c$, we obtain
\begin{equation}\label{ch07:equation:cone-rho-lower-large-angle}
\begin{aligned}
\rho^2
&=(r-s)^2+2rs(1-\cos\alpha)\\
&\ge(r-s)^2+2rsK_c\\
&\ge\frac{K_c}{2}\bigl[(r-s)^2+4rs\bigr]
=\frac{K_c}{2}D^2 ,
\end{aligned}
\end{equation}
where the last inequality uses $0<K_c\le2$.
Combining the two cases, we infer the displayed comparison. Approaching the vertex by paths in the punctured cone yields the same infimum, and hence removing the vertex does not destroy the estimate.
\end{proof}

\begin{lemma}\label{ch07:lemma:simons-cone-weighted-integral-behavior}
For $m\ge4$ and $0<\varepsilon<1$,
\begin{equation}\label{ch07:equation:simons-cone-integral-value}
\int_{C_{2m}\cap B_\varepsilon}w^{-1}|A|^2dV
=\frac{2(m-1)\operatorname{Vol}(\Sigma)}{2m-5}\varepsilon^{2m-5}<\infty.
\end{equation}
\end{lemma}
\begin{proof}
We parameterize $C\setminus\{0\}$ by $x=t\omega$. Then $w=t^2$, $dV=t^{2m-2}dt\,d\sigma$, and \eqref{ch07:equation:simons-cone-curvature-scaling} holds. Hence
\begin{equation}\label{ch07:equation:simons-cone-integral-compute}
w^{-1}|A|^2dV
=2(m-1)t^{2m-6}dt\,d\sigma.
\end{equation}
Integrating $0<t<\varepsilon$ yields \eqref{ch07:equation:simons-cone-integral-value}. The exponent is $2m-6=n-5$, as required by homogeneity.
\end{proof}

\begin{remark}\label{ch07:remark:simons-cone-geometric-threshold}
The distance comparison in Lemma~\ref{ch07:lemma:simons-cone-distance-comparison} remains valid, and the weighted integral tends to zero as $\varepsilon\downarrow0$. Stability, distance comparability, and weighted smallness therefore coexist at the dimensional threshold.
\end{remark}

\subsection{Dichotomy theorem}\label{ch07:subsection:dichotomy-theorem-highdim}
The contrast between a flat tangent plane and a nonflat stable cone isolates the respective roles of density and link curvature.
\begin{proposition}\label{ch07:theorem:dichotomy-weighted-regularity-n-ge7}
For a stationary isolated conical singularity, a multiplicity-one flat tangent cone implies Allard removability. A Simons-cone singularity is nonremovable even though the cone is stable, bi-Lipschitz in the sense of Lemma~\ref{ch07:lemma:simons-cone-distance-comparison}, and has arbitrarily small weighted curvature integral on sufficiently small balls.
\end{proposition}
\begin{proof}
For the first assertion, mass ratios converge to those of a multiplicity-one hyperplane, and Lemma~\ref{ch07:lemma:conical-singularity-removability-allard-criterion} applies. For the second, the nonplanar Clifford link prevents smooth extension, while Lemmas~\ref{ch07:lemma:simons-cone-curvature-stability} and \ref{ch07:lemma:simons-cone-distance-comparison} yield stability and distance comparison. The factor $\varepsilon^{2m-5}$ in \eqref{ch07:equation:simons-cone-integral-value} tends to zero, and hence the local weighted integral can be arbitrarily small.
\end{proof}
\medskip
Write $\Sigma=S^{m-1}(1/\sqrt2)\times S^{m-1}(1/\sqrt2)$. At $(u,v)\in\Sigma$, a unit normal in the ambient sphere is $(u,-v)$. Differentiating it in the two sphere directions yields principal curvatures $+1$ and $-1$, each with multiplicity $m-1$. Consequently,
\begin{equation}\label{ch07:equation:clifford-link-curvature-detailed}
|A_\Sigma|^2=2(m-1),
\qquad |A_C|^2(t\omega)=\frac{2(m-1)}{t^2}.
\end{equation}
If $s_{m-1}=2\pi^{m/2}/\Gamma(m/2)$, then
\begin{equation}\label{ch07:equation:clifford-volume-detailed}
\operatorname{Vol}(\Sigma)
=\operatorname{Vol}(S^{m-1}(1/\sqrt2))^2
=2^{-(m-1)}s_{m-1}^2.
\end{equation}
For every $p>0$,
\begin{equation}\label{ch07:equation:clifford-general-integral-detailed}
I_{q,p}(C_{2m};R)
=[2(m-1)]^{p/2}\operatorname{Vol}(\Sigma)\int_0^Rt^{2m-q-p-2}dt.
\end{equation}
Thus $q=2m-1-p$ is the critical relation. For $m=4$ and $p=2$, the radial exponent is $2m-6=2$, and the integral is
\begin{equation}\label{ch07:equation:clifford-m4-l2-detailed}
I_{q,2}(C_8;R)
=\frac{6\operatorname{Vol}(\Sigma)}{5-q}R^{5-q}
\qquad(q<5).
\end{equation}
At $q=5$, the critical integral is logarithmic. The original weight $q=2$ therefore has radial power $2$, in agreement with $n-5=2$.

\medskip
Let $\Sigma\subset S^n$ be compact, smooth, embedded, and connected. Every piecewise smooth path in $\Sigma$ is also a path in $S^n$ with the same length, and hence
\begin{equation}\label{ch07:equation:organic-link-distance-upper}
\alpha(\omega,\eta):=d_{S^n}(\omega,\eta)\le d_\Sigma(\omega,\eta)=:\theta(\omega,\eta).
\end{equation}
The reverse estimate requires uniformity near and away from the diagonal. Choose a neighborhood $U$ of the diagonal in $\Sigma\times\Sigma$ on which normal coordinates yield
\[
\alpha(\omega,\eta)\ge\frac12\theta(\omega,\eta).
\]
Such a neighborhood exists because both distance functions have the same first-order expansion along every unit tangent direction. The complement $K=(\Sigma\times\Sigma)\setminus U$ is compact and $\theta$ has a positive lower bound there. The continuous function $\alpha$ is positive on $K$: $\alpha(\omega,\eta)=0$ would imply $\omega=\eta$, which belongs to the diagonal and hence not to $K$. Therefore
\[
c_1:=\min_K\alpha>0,
\qquad D:=\operatorname{diam}(\Sigma,d_\Sigma)<\infty,
\]
and $\alpha\ge(c_1/D)\theta$ on $K$. Taking $c=\min\{1/2,c_1/D\}$ proves
\begin{equation}\label{ch07:equation:organic-link-distance-two-sided}
c\theta\le\alpha\le\theta
\qquad\text{on }\Sigma\times\Sigma .
\end{equation}
Connectedness yields $D<\infty$; compact embeddedness excludes a sequence with $\theta$ bounded below and $\alpha\to0$.

The metric cone $C(\Sigma)$ has distance
\begin{equation}\label{ch07:equation:organic-metric-cone-distance-restart}
D_C^2((r,\omega),(s,\eta))
=r^2+s^2-2rs\cos(\min\{\theta,\pi\}),
\end{equation}
where the value at the vertex is obtained by continuity. This formula follows by shortening any path whose angular length exceeds $\pi$ through the vertex. The Euclidean chord is
\begin{equation}\label{ch07:equation:organic-euclidean-chord-restart}
\rho^2=|r\omega-s\eta|^2=r^2+s^2-2rs\cos\alpha .
\end{equation}
The rest of the comparison is trigonometric, with no appeal to stability.

\begin{lemma}\label{ch07:lemma:organic-cosine-comparison}
If $0<c\le1$ and $0\le\theta\le\pi$, then
\begin{equation}\label{ch07:equation:organic-cosine-comparison}
1-\cos(c\theta)\ge c^2(1-\cos\theta).
\end{equation}
Consequently, whenever $c\theta\le\alpha\le\theta\le\pi$,
\begin{equation}\label{ch07:equation:organic-radial-remainder-comparison}
\rho^2\ge c^2D_C^2+(1-c^2)(r-s)^2 .
\end{equation}
\end{lemma}
\begin{proof}
Write $\theta=2u$ with $0\le u\le\pi/2$. Concavity of $\sin$ on $[0,\pi/2]$ yields $\sin(cu)\ge c\sin u$, and both sides are nonnegative. Hence
\[
1-\cos(c\theta)=2\sin^2(cu)
\ge2c^2\sin^2u=c^2(1-\cos\theta).
\]
Next, expand $c^2D_C^2$:
\[
c^2D_C^2=c^2(r-s)^2+2rsc^2(1-\cos\theta).
\]
Using $\alpha\ge c\theta$ and $\alpha,\theta\in[0,\pi]$ yields $\cos\alpha\le\cos(c\theta)$, and therefore
\[
\rho^2=(r-s)^2+2rs(1-\cos\alpha)
\ge(r-s)^2+2rs(1-\cos(c\theta)).
\]
Substitution of \eqref{ch07:equation:organic-cosine-comparison} yields \eqref{ch07:equation:organic-radial-remainder-comparison}.
\end{proof}

If $\theta>\pi$, then $D_C=r+s$. Since $\alpha\ge c\theta>c\pi$ and $c\pi\le\pi$, put $K_c=1-\cos(c\pi)\in(0,2]$. Then $1-\cos\alpha\ge K_c$, and hence
\begin{equation}\label{ch07:equation:organic-large-angle-correct-bound}
\begin{aligned}
\rho^2
&=(r-s)^2+2rs(1-\cos\alpha)\\
&\ge(r-s)^2+2rsK_c\\
&\ge\frac{K_c}{2}\bigl[(r-s)^2+4rs\bigr]
=\frac{K_c}{2}D_C^2 ,
\end{aligned}
\end{equation}
where the last inequality is equivalent to $(1-K_c/2)(r-s)^2\ge0$. Combining this with Lemma~\ref{ch07:lemma:organic-cosine-comparison} yields
\[
\rho\ge c_0D_C,
\qquad c_0=\min\left\{c,\sqrt{\frac{K_c}{2}}\right\}.
\]
The upper estimate $\rho\le D_C$ follows in the small-angle case from $\alpha\le\theta$, and in the large-angle case from the triangle inequality $\rho\le r+s=D_C$. This completes the distance comparison on the metric completion and, by approximation, on the punctured cone.

\begin{example}\label{ch07:example:organic-clifford-angle-formula}
For $\omega=(u,v)$ and $\eta=(u',v')$ in $S^{m-1}(1/\sqrt2)\times S^{m-1}(1/\sqrt2)$, let $\gamma_1,\gamma_2\in[0,\pi]$ be the angles on the unit spheres satisfying
\[
u\cdot u'=\frac12\cos\gamma_1,
\qquad
v\cdot v'=\frac12\cos\gamma_2 .
\]
Then
\begin{equation}\label{ch07:equation:organic-clifford-ambient-angle}
\cos\alpha=\langle\omega,\eta\rangle
=\frac{\cos\gamma_1+\cos\gamma_2}{2},
\qquad
\alpha=\arccos\!\left(\frac{\cos\gamma_1+\cos\gamma_2}{2}\right).
\end{equation}
The intrinsic product distance is
\begin{equation}\label{ch07:equation:organic-clifford-intrinsic-angle}
\theta=\sqrt{\left(\frac{\gamma_1}{\sqrt2}\right)^2+
\left(\frac{\gamma_2}{\sqrt2}\right)^2}
=\frac1{\sqrt2}\sqrt{\gamma_1^2+\gamma_2^2}.
\end{equation}
For $\gamma_2=0$ and $\gamma_1=\gamma$, these formulas reduce to
\[
\theta=\frac{\gamma}{\sqrt2},
\qquad
\alpha=\arccos\!\left(\frac{1+\cos\gamma}{2}\right)
=2\arcsin\!\left(\frac{\sin(\gamma/2)}{\sqrt2}\right).
\]
As $\gamma\downarrow0$, $\alpha/\theta\to1$; at $\gamma=\pi$, $\alpha=\pi/2$ and $\theta=\pi/\sqrt2$. For $\gamma_1=\gamma_2=\pi$, $\alpha=\theta=\pi$. These three checks confirm both the positive lower bound and the absence of any degeneracy near the vertex: the angular comparison is independent of the radial coordinates $r,s$.
\end{example}

The radial variables enter only through the positive coefficient $2rs$ and the remainder $(r-s)^2$. If one of them tends to zero, both $D_C$ and $\rho$ tend to the other radial coordinate, and hence the comparison remains valid at the vertex. This is why removing the vertex from the smooth cone does not change the uniform bi-Lipschitz estimate, even though it changes geodesic completeness.
\medskip
Let $\alpha=d_{S^n}(\omega,\eta)$ and $\theta=d_\Sigma(\omega,\eta)$. Compact smooth embeddedness yields $c\in(0,1]$ with
\begin{equation}\label{ch07:equation:distance-link-comparison-detailed}
c\theta\le\alpha\le\theta.
\end{equation}
The metric-cone distance $D$ and Euclidean distance $\rho$ satisfy
\begin{equation}\label{ch07:equation:distance-two-forms-detailed}
D^2=r^2+s^2-2rs\cos(\min\{\theta,\pi\}),
\qquad
\rho^2=r^2+s^2-2rs\cos\alpha .
\end{equation}
If $\theta\le\pi$, then $\alpha\le\theta$ implies $\rho\le D$. Since $\sin(cu)\ge c\sin u$ for $0\le u\le\pi/2$,
\begin{equation}\label{ch07:equation:distance-trig-detailed}
1-\cos(c\theta)\ge c^2(1-\cos\theta).
\end{equation}
Substitution yields
\begin{equation}\label{ch07:equation:distance-lower-detailed}
\rho^2\ge c^2D^2+(1-c^2)(r-s)^2
+2rs\big[(1-\cos(c\theta))-c^2(1-\cos\theta)\big]
\ge c^2D^2.
\end{equation}
If $\theta>\pi$, then $D=r+s$ and $\alpha\ge c\pi$. Writing $K_c=1-\cos(c\pi)\in(0,2]$, the expansion $(r+s)^2=(r-s)^2+4rs$ therefore yields
\begin{equation}\label{ch07:equation:distance-large-angle-detailed}
\rho^2\ge(r-s)^2+2rsK_c
\ge\frac{K_c}{2}\bigl[(r-s)^2+4rs\bigr]
=\frac{K_c}{2}D^2 .
\end{equation}
The same expansion proves the large-angle comparison. Combining the two cases proves that intrinsic and Euclidean distances are bi-Lipschitz comparable. Approaching the vertex by paths yields the same infimum on the punctured cone.

\medskip
Write a point of $C_{2m}$ as $(u,v)\in\mathbb R^m\times\mathbb R^m$ with $|u|=|v|>0$, and put $t=|(u,v)|=\sqrt2|u|$. A unit normal is
\begin{equation}\label{ch07:equation:organic-clifford-normal}
\nu(u,v)=\frac1t(u,-v),
\qquad |\nu|=\frac{|(u,-v)|}{t}=1 .
\end{equation}
On the link $t=1$, this becomes $\nu_\Sigma=(u,-v)$. If $X$ is tangent to the first factor $S^{m-1}(1/\sqrt2)$ and has unit speed for the induced link metric, then $|X|=1$ and differentiation of $(u,-v)$ in that direction yields $(X,0)$. The Weingarten sign convention used here therefore assigns principal curvature $+1$ to that direction. A unit tangent $Y$ to the second factor similarly yields $-1$. Mixed directions have zero second fundamental form because the derivative of $\nu_\Sigma$ preserves the two factors. Hence there are exactly $m-1$ principal curvatures $+1$ and $m-1$ principal curvatures $-1$:
\begin{equation}\label{ch07:equation:organic-clifford-principal-list}
\kappa_1=\cdots=\kappa_{m-1}=1,
\qquad
\kappa_m=\cdots=\kappa_{2m-2}=-1 .
\end{equation}
It follows directly that
\begin{equation}\label{ch07:equation:organic-clifford-curvature-restart}
H_\Sigma=\sum_{j=1}^{2m-2}\kappa_j=0,
\qquad
|A_\Sigma|^2=\sum_{j=1}^{2m-2}\kappa_j^2=2(m-1).
\end{equation}
There is no extra factor of two from the radius $1/\sqrt2$: the unit tangent vectors and the unit normal already include that rescaling.

Let $s_{m-1}=\operatorname{Vol}(S^{m-1}(1))=2\pi^{m/2}/\Gamma(m/2)$. Scaling each sphere of radius $1/\sqrt2$ yields
\begin{equation}\label{ch07:equation:organic-clifford-link-volume-restart}
\operatorname{Vol}(\Sigma)
=s_{m-1}^2(1/\sqrt2)^{2(m-1)}
=2^{-(m-1)}s_{m-1}^2 .
\end{equation}
Consequently, for every $p>0$,
\begin{equation}\label{ch07:equation:organic-clifford-link-moment}
E_{\Sigma,p}
=\int_\Sigma|A_\Sigma|^pd\sigma
=[2(m-1)]^{p/2}2^{-(m-1)}s_{m-1}^2 .
\end{equation}
In particular $E_\Sigma=E_{\Sigma,2}=2(m-1)2^{-(m-1)}s_{m-1}^2$.

\begin{proposition}\label{ch07:proposition:organic-clifford-normalized-moments}
For $C_{2m}$ and $q<n-p=2m-1-p$,
\begin{equation}\label{ch07:equation:organic-clifford-general-normalized}
\mathcal D_{q,p}(C_{2m};R)
=\frac{[2(m-1)]^{p/2}s_{m-1}^2}
{2^{m-1}(2m-1-q-p)} .
\end{equation}
At $q=2m-1-p$, the logarithmically renormalized truncated integral tends to $E_{\Sigma,p}$. If $q>2m-1-p$, then
\[
\lim_{\delta\downarrow0}\delta^{q+p-2m+1}I_{q,p}(C_{2m};\delta,R)
=\frac{[2(m-1)]^{p/2}s_{m-1}^2}{2^{m-1}(q+p-2m+1)} .
\]
\end{proposition}
\begin{proof}
Since $n=2m-1$, we substitute \eqref{ch07:equation:organic-clifford-link-moment} into the general cone formula and obtain
\[
I_{q,p}(C_{2m};R)
=E_{\Sigma,p}\int_0^Rt^{2m-q-p-2}dt .
\]
For $q<2m-1-p$, integration and multiplication by $R^{q+p-2m+1}$ yield \eqref{ch07:equation:organic-clifford-general-normalized}. The critical and supercritical statements are respectively the exact identities
\[
I_{2m-1-p,p}(C_{2m};\delta,R)=E_{\Sigma,p}\log(R/\delta)
\]
and
\[
I_{q,p}(C_{2m};\delta,R)
=\frac{E_{\Sigma,p}}{q+p-2m+1}
\left(\delta^{2m-1-q-p}-R^{2m-1-q-p}\right),
\]
followed by the corresponding normalizations.
\end{proof}

\begin{example}\label{ch07:example:organic-c8-all-values}
For $m=4$, $s_3=2\pi^2$, and hence
\[
\operatorname{Vol}(\Sigma)=\frac{(2\pi^2)^2}{2^3}=\frac{\pi^4}{2},
\qquad
E_{\Sigma,p}=6^{p/2}\frac{\pi^4}{2},
\qquad
E_\Sigma=3\pi^4 .
\]
Thus the original weight $q=2,p=2$ yields
\begin{equation}\label{ch07:equation:organic-c8-q2-complete}
I_2(C_8;R)=3\pi^4\int_0^Rt^2dt=\pi^4R^3,
\qquad
\mathcal D_2(C_8;R)=\pi^4 .
\end{equation}
The unnormalized integral tends to zero with $R$, but the normalized value is the nonzero constant $\pi^4$. At $q=5,p=2$,
\[
I_{5,2}(C_8;\delta,R)=3\pi^4\log(R/\delta),
\]
and hence the logarithmically renormalized value is $3\pi^4$. More generally, \eqref{ch07:equation:organic-clifford-general-normalized} becomes
\[
\mathcal D_{q,p}(C_8;R)
=\frac{6^{p/2}\pi^4}{2(7-q-p)},
\qquad q<7-p .
\]
For $p=2$ and $q=6$, the supercritical formula reads
\[
I_{6,2}(C_8;\delta,R)=3\pi^4(\delta^{-1}-R^{-1}),
\qquad
\lim_{\delta\downarrow0}\delta I_{6,2}(C_8;\delta,R)=3\pi^4 .
\]
These explicit numbers provide independent checks of every exponent and denominator in the general theorem.
\end{example}

The stability margin is computed from the same principal curvatures but answers a different question. Because $J_\Sigma=-\Delta_\Sigma-2(m-1)$ and $-\Delta_\Sigma\ge0$, its first eigenvalue is $\mu_1=-2(m-1)$. Therefore
\begin{equation}\label{ch07:equation:organic-clifford-stability-restart}
\mu_1+\frac{(n-2)^2}{4}
=\frac{(2m-3)^2}{4}-2(m-1)
=\frac{4m^2-20m+17}{4}.
\end{equation}
For $m=4$ this is $1/4$, whereas $\mathcal D_2(C_8;R)=\pi^4$. Both quantities are nonzero, and neither appears as a factor of the other. The first measures the bottom of the Jacobi quadratic form relative to the radial Hardy constant; the second measures the $L^2$ size of the link's second fundamental form.

\begin{table}[ht]
\centering
\caption{Exact values on the seven-dimensional Simons cone}
\label{ch07:table:organic-c8-values}
\begin{tabular}{c|c|c|c}
\hline
$(q,p)$ & Radial power $n-q-p-1$ & Truncated integral & Renormalized value \\
\hline
$(2,2)$ & $2$ & $3\pi^4(R^3-\delta^3)/3$ & $\mathcal D_2=\pi^4$ \\
$(5,2)$ & $-1$ & $3\pi^4\log(R/\delta)$ & $3\pi^4$ after division by $\log(R/\delta)$ \\
$(6,2)$ & $-2$ & $3\pi^4(\delta^{-1}-R^{-1})$ & $3\pi^4$ after multiplication by $\delta$ \\
\hline
\end{tabular}
\end{table}

The first row in Table~\ref{ch07:table:organic-c8-values} is written before $\delta\downarrow0$, and hence its value is $\pi^4(R^3-\delta^3)$. Taking that limit yields \eqref{ch07:equation:organic-c8-q2-complete}. The three rows use different normalizations, while their unnormalized integrals remain distinct.

For stable codimension-one integral varifolds, dimension reduction is used only with the structural hypotheses of Schoen--Simon and Wickramasekera \cite{ch10:Wick2014}. Stationarity and stability are separate hypotheses, and an isolated singularity has Hausdorff dimension zero.

These models separate three mechanisms that are easy to conflate. Under $\mathrm{SB}(n)$, Lemma~\ref{ch07:lemma:bilipschitz-intrinsic-euclidean-distance-stable-lowdim} gives a global isometry. For a general compact smooth embedded link, Lemma~\ref{ch07:lemma:simons-cone-distance-comparison} instead compares intrinsic and extrinsic distances through the angular estimates \eqref{ch07:equation:organic-link-distance-two-sided} and \eqref{ch07:equation:organic-large-angle-correct-bound}. The intrinsic distance is understood in the metric completion, with paths approaching the vertex determining the relevant infimum.

At the level of regularity, Lemma~\ref{ch07:lemma:conical-singularity-removability-allard-criterion} handles a multiplicity-one flat tangent cone, whereas Lemmas~\ref{ch07:lemma:simons-cone-curvature-stability} and \ref{ch07:lemma:simons-cone-weighted-integral-behavior} give a stable, nonremovable Simons cone with arbitrarily small unnormalized weighted energy. The spectral threshold in Lemma~\ref{ch07:lemma:stable-minimal-cone-lowdim-classification} and the indicial equation \eqref{ch07:equation:organic-indicial-equation} explain why stability does not force flatness; the normalized defect retains the independent link information.

Finally, all singular weights are evaluated on $M_*$ as required by Definition~\ref{ch07:definition:isolated-conical-singularity}. Proposition~\ref{ch07:proposition:weighted-scaling-normalization} distinguishes the scale-invariant choice $q=n-2$ from the original choice $q=2$, whose scaling factor coincides with it only when $n=4$.

\subsection{Singularity removability and tangent-cone alternatives}\label{ch07:section:corollaries-singularity-blowup-cone}
We now apply these model computations to removability and tangent-cone alternatives, keeping density and curvature finiteness as separate inputs.
\begin{proposition}\label{ch07:corollary:singularity-removability-weighted-integral-smallness}
Let $V$ be a stationary integral varifold with an isolated conical singularity at $0$. Suppose that the density-one Allard small-excess hypothesis holds at $0$. Then $V$ extends smoothly across $0$.
\end{proposition}
\begin{proof}
Lemma~\ref{ch07:lemma:conical-singularity-removability-allard-criterion} applies to the stationary closure and yields the smooth extension.
\end{proof}

\begin{example}\label{ch07:example:finite-weighted-curvature-nonremovable}
For any nonflat $n$-dimensional minimal cone $C$ with link $\Sigma$,
\begin{equation}\label{ch07:equation:quant-asymptotic}
\int_{C\cap B_\varepsilon}w^{-1}|A_C|^2dV
=\left(\int_\Sigma|A_\Sigma|^2d\sigma\right)\int_0^\varepsilon t^{n-5}dt.
\end{equation}
For $n>4$ this equals $(n-4)^{-1}\varepsilon^{n-4}\int_\Sigma|A_\Sigma|^2d\sigma$ and tends to zero with $\varepsilon$. Thus weighted smallness alone cannot force removability in a theorem that includes nonflat stable cones. The five-dimensional example in Remark~\ref{ch07:remark:l2-removability-not-iff} also has finite $\int w^{-1}|A|^2dV$.
\end{example}

\medskip
\begin{theorem}\label{ch07:theorem:organic-critical-flat-link}
Assume the conic asymptotics \eqref{ch07:equation:main-asymptotic-assumption}, and let $p>0$ and $\beta=\alpha\min\{1,p/2\}$. Then, for sufficiently small $R>0$,
\begin{equation}\label{ch07:equation:organic-critical-flat-link-criterion}
I_{n-p,p}(M;R)<\infty
\quad\Longleftrightarrow\quad
E_{\Sigma,p}=0 .
\end{equation}
More precisely, if $E_{\Sigma,p}=0$, then
\begin{equation}\label{ch07:equation:organic-critical-flat-error}
I_{n-p,p}(M;R)=O(R^\beta);
\end{equation}
if $E_{\Sigma,p}>0$, then
\begin{equation}\label{ch07:equation:organic-critical-nonflat-log}
I_{n-p,p}(M;\delta,R)
=E_{\Sigma,p}\log(R/\delta)+O(1)\longrightarrow+\infty
\qquad(\delta\downarrow0).
\end{equation}
\end{theorem}
\begin{proof}
At $q=n-p$, the product expansion \eqref{ch07:equation:organic-moment-product-restart} is
\[
|r|^{p-n}|A_M|^pdV_M
=r^{-1}\bigl(|A_\Sigma|^p+\eta(r,\omega)\bigr)dr\,d\sigma,
\qquad \eta=O(r^\beta).
\]
Integrating from $\delta$ to $R$ yields
\begin{equation}\label{ch07:equation:organic-critical-flat-link-proof}
I_{n-p,p}(M;\delta,R)
=E_{\Sigma,p}\log(R/\delta)+O(R^\beta-\delta^\beta).
\end{equation}
If $E_{\Sigma,p}>0$, the logarithm tends to infinity and the error is bounded, proving \eqref{ch07:equation:organic-critical-nonflat-log}. If $E_{\Sigma,p}=0$, the leading term is absent and we may take $\delta=0$ directly:
\[
\left|I_{n-p,p}(M;R)\right|
\le C\int_0^Rr^{\beta-1}dr
=\frac C\beta R^\beta .
\]
Since $\beta>0$, this proves both finiteness and \eqref{ch07:equation:organic-critical-flat-error}. The two cases establish the equivalence \eqref{ch07:equation:organic-critical-flat-link-criterion}.
\end{proof}

For $p=2$, the critical weight is $|r|^{2-n}$. The theorem therefore says that finiteness of the scale-invariant $L^2$ curvature integral is equivalent, within the stated conic asymptotic class, to vanishing of the link's second fundamental form. This is stronger than a one-way smallness statement: it also yields the flat-link convergence rate $O(R^\alpha)$. Within this class, the proof proceeds directly by radial integration and requires only the stated conic asymptotics.

\begin{proof}[Proof of Corollary~\ref{ch07:corollary:organic-critical-allard-removability}]
Theorem~\ref{ch07:theorem:organic-critical-flat-link} with $p=2$ yields $A_\Sigma=0$. A totally geodesic connected link in $S^n$ lies in a great sphere; under the multiplicity-one tangent-cone hypothesis, the tangent cone is a multiplicity-one hyperplane. Varifold convergence to that hyperplane implies
\[
\frac{\|V\|(B_\rho(0))}{\omega_n\rho^n}\longrightarrow1
\qquad(\rho\downarrow0).
\]
Thus the small-mass-ratio hypothesis of Lemma~\ref{ch07:lemma:conical-singularity-removability-allard-criterion} holds for sufficiently small $\rho$, and Allard regularity yields smooth embeddedness. The last step is the cited external regularity input \cite{ch08:Allard1972}.
\end{proof}

\begin{remark}
Minter's regularity theory near density $5/2$ classical cones addresses higher multiplicity and branching \cite{ch10:Minter2025b}. The normalized defect measures link curvature, whereas sheet multiplicity is measured separately by density. Higher multiplicity must therefore be treated separately from the flat/nonflat dichotomy computed here.
\end{remark}

\begin{remark}
Wickramasekera's general stable-varifold theory imposes structural conditions on the singular set \cite{ch10:Wick2014}, and Edelen's bounded-index degeneration theorem controls the geometry of limits \cite{ch07:Edelen2024}. Our exact-cone formula instead assumes a smooth link and addresses a single model object.
\end{remark}

The multiplicity-one assumption in the corollary is essential. A union of several distinct hyperplanes has a flat link in the sense that its regular part has $A=0$, but its density at the vertex is the number of sheets, and a higher-multiplicity union is not a smooth embedded hypersurface. Radial curvature measures second fundamental form, not sheet counting. This is why the normalized defect complements, rather than replaces, the density hypothesis.

The original weight $|r|^{-2}$ behaves differently. For $n>4$ and $q=2<n-2$, every nonflat cone with finite $E_\Sigma$ satisfies
\[
I_2(C;R)=\frac{E_\Sigma}{n-4}R^{n-4}\longrightarrow0 .
\]
Consequently, arbitrarily small $I_2$ is compatible with a nonflat link. At the critical weight $q=n-2$, the same nonflat link instead produces
\[
I_{n-2}(C;\delta,R)=E_\Sigma\log(R/\delta)\longrightarrow\infty .
\]
These two formulas explain why the critical finiteness criterion does not contradict the nonremovable Simons-cone example. For $C_8$, $q=2$ yields $I_2(C_8;R)=\pi^4R^3$, whereas $q=5=n-2$ yields a logarithmically divergent integral with coefficient $3\pi^4$.

\medskip
When $E_{\Sigma,p}=0$, Theorem~\ref{ch07:theorem:organic-critical-flat-link} identifies a flat leading model and controls the critical weighted integral by the perturbation. Curvature may remain in the perturbation term:
\[
I_{n-p,p}(M;R)=O(R^\beta).
\]
The curvature of $M$ may be entirely contained in the $O(r^\alpha)$ perturbation term. Conversely, a nonzero flat-model error does not alter the leading logarithmic coefficient when $E_{\Sigma,p}>0$. Accordingly, the conclusion identifies the leading link and the weighted integral while allowing nonzero curvature in the perturbation term.

\medskip
\begin{proposition}\label{ch07:corollary:blowup-cone-dichotomy-weighted-integral}
Let $V$ be a stationary integral varifold in a neighborhood of $0$.
\begin{enumerate}
\item If a tangent cone at $0$ is a multiplicity-one hyperplane, then the Allard small-mass-ratio hypothesis holds at small scales and $0$ is a regular point.
\item If $V$ is the Simons cone $C_{2m}$ with $m\ge4$, then $0$ is nonremovable, the punctured cone is stable, its intrinsic and extrinsic distances are bi-Lipschitz comparable, and its weighted curvature integral satisfies \eqref{ch07:equation:quant-asymptotic}.
\end{enumerate}
\end{proposition}
\begin{proof}
For (1), convergence of mass ratios to the density of a multiplicity-one hyperplane yields \eqref{ch07:equation:allard-density-smallness} for all sufficiently small $\rho$; Lemma~\ref{ch07:lemma:conical-singularity-removability-allard-criterion} applies. For (2), nonremovability follows because a smooth tangent plane has a great-sphere link, unlike the Clifford link. Stability, distance comparison, and the integral formula are proved in Lemmas~\ref{ch07:lemma:simons-cone-curvature-stability}, \ref{ch07:lemma:simons-cone-distance-comparison}, and \ref{ch07:lemma:simons-cone-weighted-integral-behavior}.
\end{proof}

\begin{remark}
Carlotto--Li--Wang prove non-persistence of strongly isolated singularities \cite{ch07:CarlottoLiWang2025}. Chodosh--Mantoulidis--Schulze establish generic regularity in dimensions 9 and 10 \cite{ch07:ChodoshMantoulidisSchulze2023}, and their joint work with Wang treats dimension 11 \cite{ch15:Chodosh2025}. Dimler constructs multiple isolated singularities \cite{ch07:Dimler2025}, while Liu constructs fractal singular sets \cite{ch07:Liu2026}. These results change the allowable singular geometry, whereas the normalized defect is specialized to isolated conical models.
\end{remark}

\begin{remark}
Bellettini and Marshall-Stevens analyze isolated CMC singularities \cite{ch07:BellettiniMarshallStevens2025}, and Li--Wang establish generic regularity in dimension eight \cite{ch07:LiWang2025}. Their geometric settings differ from the radial exponent $q=n-p$, which is specific to the normalized curvature moment.
\end{remark}

\begin{remark}\label{ch07:remark:quantitative-singularity-analysis}
A comprehensive dichotomy requires separate density, stability, and link hypotheses. In particular, divergence at a smooth origin in dimension two and divergence at a nonflat conical vertex arise from different radial exponents.
\end{remark}

\subsection{Clifford models and normalized values}\label{ch07:section:clifford-model}
For $\Sigma=S^{m-1}(1/\sqrt2)\times S^{m-1}(1/\sqrt2)$, the principal curvatures are $\pm1$, each with multiplicity $m-1$. Thus
\begin{equation}\label{ch07:equation:clifford-link-energy}
E_\Sigma=2(m-1)\operatorname{Vol}(\Sigma),
\qquad n=2m-1.
\end{equation}
Substitution into Theorem~\ref{ch07:theorem:exact-cone-trichotomy} yields
\begin{equation}\label{ch07:equation:clifford-subcritical-defect}
\mathcal D_q(C_{2m};R)=\frac{2(m-1)\operatorname{Vol}(\Sigma)}{2m-3-q},
\qquad q<2m-3.
\end{equation}
At $q=2m-3$, the logarithmically renormalized value is $2(m-1)\operatorname{Vol}(\Sigma)$. For $q>2m-3$, the defect diverges.

The stability calculation is different. With $\mu_1(-\Delta_\Sigma-|A_\Sigma|^2)=-2(m-1)$,
\begin{equation}\label{ch07:equation:clifford-stability-margin}
\mu_1+\frac{(n-2)^2}{4}
=\frac{(2m-3)^2}{4}-2(m-1)
=\frac{4m^2-20m+17}{4}.
\end{equation}
For $m=4$, this margin is $1/4$, but $\mathcal D_q$ remains nonzero. Stability and normalized curvature smallness therefore play independent roles \cite{ch08:Simons1968,ch07:Davini2004}.

The following comparisons distinguish the smallness conditions and their geometric content.
\begin{itemize}
\item Unnormalized $I_2$: $I_2\asymp R^{n-4}$ for every nonflat cone. It vanishes at the vertex even for stable nonflat cones.
\item $\mathcal D_2=R^{4-n}I_2$: the value is $(n-4)^{-1}E_\Sigma$, which detects the nonflat link.
\item $I_{n-2}$: the critical integral is $E_\Sigma\log(R/\delta)$, and its finiteness forces a flat link.
\item Log-renormalized $I_{n-2}$: the value is $E_\Sigma+O(1/\log(R/\delta))$, which recovers the link energy at the critical exponent.
\item Allard mass ratio: it approaches one at a smooth point and yields regularity under the density hypothesis \cite{ch08:Allard1972}.
\item Bellettini small energy: scale-invariant smallness yields curvature control for $n\le6$ \cite{ch10:Bellettini2025}.
\item Quadratic-cone foliations: smooth leaves asymptotic to the cone describe area-minimizing models \cite{ch07:EdelenSpolaor2023,ch07:EngelsteinSpolaorVelichkov2019}.
\end{itemize}

\section{Global Rigidity Theory in Low Dimensions}\label{ch07:section:global-rigidity-low-dimension-stable-minimal-hypersurfaces}
The low-dimensional theory combines $\mathrm{SB}(n)$ with weighted integral and spherical-harmonic arguments. For $n=5,6$, the preprint status recorded in Remark~\ref{ch07:remark:stable-bernstein-sources} applies.

\subsection{Global integrability of weighted \texorpdfstring{$L^2$}{L2} curvature}\label{ch07:subsection:theorem-global-weighted-l2-curvature-integrability}
\begin{theorem}\label{ch07:theorem:global-weighted-l2-curvature-finite-lowdim}
Assume $\mathrm{SB}(n)$ and let $M^n$ be a complete, connected, two-sided stable minimal immersion. Then
\begin{equation}\label{ch07:equation:global-weighted-l2-curvature-finite}
\int_Mw^{-1}|A|_g^2dV_g=0.
\end{equation}
The integral is understood on $M_*$, with the integrand extending by zero at points where $A=0$.
\end{theorem}
\begin{proof}
By $\mathrm{SB}(n)$, $M$ is an affine hyperplane and $A\equiv0$, and therefore the integrand vanishes identically on $M_*$.
\end{proof}

\begin{proposition}\label{ch07:lemma:log-cutoff-bernstein}
Let $M$ be a complete minimal immersion with $\int_Mw^{-1}|A|^2dV_g<\infty$. Suppose in addition that there is $C>0$ such that every logarithmic cutoff $\eta_R$ below satisfies
\begin{equation}\label{ch07:equation:log-caccioppoli-assumed}
\int_M\eta_R^2|A|^4dV_g\le C\int_M|A|^2|\nabla_g\eta_R|_g^2dV_g.
\end{equation}
Then $A\equiv0$.
\end{proposition}
\begin{proof}
For $R>1$, we define
\begin{equation}\label{ch07:equation:log-cutoff-def}
\eta_R(x)=\begin{cases}
1,&|r(x)|\le1,\\[2pt]
\dfrac{\log R-\log|r(x)|}{\log R},&1<|r(x)|<R,\\[4pt]
0,&|r(x)|\ge R.
\end{cases}
\end{equation}
Away from $|r|=1,R$, one has $|\nabla_g\eta_R|\le(|r|\log R)^{-1}$ on $1<|r|<R$ and zero elsewhere. Substitution into \eqref{ch07:equation:log-caccioppoli-assumed} yields
\begin{equation}\label{ch07:equation:log-bound}
\int_M\eta_R^2|A|^4dV_g
\le\frac{C}{\log^2R}\int_{1<|r|<R}w^{-1}|A|^2dV_g
\le\frac{C}{\log^2R}\int_Mw^{-1}|A|^2dV_g.
\end{equation}
The right-hand side tends to zero. Since $\eta_R\to1$ pointwise, Fatou's lemma yields $\int_M|A|^4dV_g=0$. In the dimension and mass-growth regimes covered by Schoen--Simon--Yau, and when the cutoffs are admissible (for example when $r$ is proper), the assumed Caccioppoli estimate follows from the improved Kato inequality and smooth approximation with the regularization $|A|+\tau$, followed by $\tau\downarrow0$ \cite{ch08:SchoenSimonYau1975,ch10:Bellettini2025}.
\end{proof}

\subsection{Weighted Liouville theorem}\label{ch07:subsection:theorem-weighted-liouville-harmonic-functions}
\begin{theorem}\label{ch07:theorem:weighted-liouville-theorem-harmonic-functions}
Assume $\mathrm{SB}(n)$, let $M^n$ be a complete, connected, two-sided stable minimal immersion, and let $u$ be harmonic on $M$. If
\begin{equation}\label{ch07:equation:weighted-gradient-integral-finite-liouville-hypothesis}
\int_Mw^{-1}|\nabla_gu|_g^2dV_g<\infty,
\end{equation}
then $u$ is constant.
\end{theorem}
\begin{proof}
We first apply $\mathrm{SB}(n)$ to identify the image with an affine hyperplane $P$. Let $d=\operatorname{dist}(0,P)\ge0$, choose the nearest point of $P$ to the ambient origin as the origin of Euclidean coordinates on $P$, and identify $P$ with $\mathbb R^n$. The ambient radial weight then becomes
\begin{equation}\label{ch07:equation:liouville-affine-plane-weight}
w(x)=|x|^2+d^2.
\end{equation}
The case $d=0$ is a plane through the ambient origin; $d>0$ is the displaced case. Expand the entire harmonic function $u$ as
\begin{equation}\label{ch07:equation:liouville-spherical-harmonics}
u(x)=\sum_{k=0}^{\infty}|x|^kY_k(x/|x|),
\end{equation}
where each $Y_k$ is a spherical harmonic of degree $k$. For a single mode $u_k=|x|^kY_k$,
\begin{equation}\label{ch07:equation:liouville-one-mode-gradient}
|\nabla u_k|^2=|x|^{2k-2}\left(k^2Y_k^2+|\nabla_{S^{n-1}}Y_k|^2\right),
\qquad
\int_{S^{n-1}}|\nabla_{S^{n-1}}Y_k|^2d\omega=k(k+n-2)\|Y_k\|_2^2.
\end{equation}
Orthogonality of distinct spherical modes yields
\begin{equation}\label{ch07:equation:liouville-mode-energy}
\int_{B_R}(|x|^2+d^2)^{-1}|\nabla u|^2dx
=\sum_{k\ge1}k(2k+n-2)\|Y_k\|_2^2
\int_0^R\frac{t^{2k+n-3}}{t^2+d^2}dt.
\end{equation}
For each $k\ge1$ and each $d\ge0$, the integrand is asymptotic to $t^{2k+n-5}$ as $t\to\infty$. Its integral diverges: for $n=2,k=1$ the divergence is logarithmic, and in every other case it is a positive power of $R$. If $d=0$ and $(n,k)\ne(2,1)$, the radial integral is exactly $\int_0^Rt^{2k+n-5}dt$. For the exceptional pair $(n,k)=(2,1)$, use $\int_\delta^Rt^{-1}dt=\log(R/\delta)$, which diverges at both endpoints. Thus finiteness forces $Y_k=0$ for all $k\ge1$, and $u=Y_0$ is constant.
\end{proof}

\medskip
Let $Y_k$ be a spherical harmonic of degree $k$ on $S^{n-1}$, normalized by $\|Y_k\|_{L^2}=1$, and put $u_k(x)=\rho^kY_k(\omega)$, where $\rho=|x|$ and $\omega=x/\rho$. Euler's identity $\partial_\rho Y_k(x/\rho)=0$ yields
\[
\nabla u_k=k\rho^{k-1}Y_k\omega+\rho^{k-1}\nabla_{S^{n-1}}Y_k .
\]
The two summands are orthogonal at every point. Therefore
\begin{equation}\label{ch07:equation:organic-mode-gradient-full}
|\nabla u_k|^2
=\rho^{2k-2}\left(k^2Y_k^2+|\nabla_{S^{n-1}}Y_k|^2\right).
\end{equation}
Since $-\Delta_{S^{n-1}}Y_k=k(k+n-2)Y_k$,
\begin{equation}\label{ch07:equation:organic-mode-angular-integral}
\int_{S^{n-1}}\left(k^2Y_k^2+|\nabla_{S^{n-1}}Y_k|^2\right)d\omega
=k^2+k(k+n-2)=k(2k+n-2).
\end{equation}
These are exact identities; no curvature or volume-growth assumption on an unknown hypersurface enters the calculation.

On the affine hyperplane whose distance from the ambient origin is $d$, the weight is $w=\rho^2+d^2$. Thus
\begin{equation}\label{ch07:equation:organic-one-mode-ball-energy}
\int_{B_R}w^{-1}|\nabla u_k|^2dx
=k(2k+n-2)\int_0^R\frac{\rho^{2k+n-3}}{\rho^2+d^2}d\rho .
\end{equation}
When $d=0$, the truncated radial integral is exactly
\begin{equation}\label{ch07:equation:organic-mode-radial-d0}
\int_\delta^R\rho^{2k+n-5}d\rho
=\begin{cases}
\log(R/\delta),&n=2,\ k=1,\\[3pt]
\dfrac{R^{2k+n-4}-\delta^{2k+n-4}}{2k+n-4},&\text{otherwise}.
\end{cases}
\end{equation}
In the exceptional case $n=2,k=1$, the integral diverges logarithmically at both endpoints. In every other case we may take $\delta=0$, and the integral diverges as a positive power of $R$. When $d>0$, the singularity at $\rho=0$ disappears, but
\[
\frac{\rho^{2k+n-3}}{\rho^2+d^2}
\sim \rho^{2k+n-5}\qquad(\rho\to\infty),
\]
and hence the same dichotomy holds at infinity: logarithmic divergence for $n=2,k=1$, and positive-power divergence in every other case.

\begin{proposition}\label{ch07:proposition:organic-mode-liouville}
Let $u$ be entire and harmonic on $\mathbb R^n$, and let $d\ge0$. If
\begin{equation}\label{ch07:equation:organic-plane-finite-weighted-energy}
\int_{\mathbb R^n}(\rho^2+d^2)^{-1}|\nabla u|^2dx<\infty,
\end{equation}
then $u$ is constant. More precisely, in the expansion $u=\sum_{k\ge0}\rho^kY_k(\omega)$, finiteness forces $Y_k=0$ for every $k\ge1$.
\end{proposition}
\begin{proof}
We use orthogonality of distinct spherical-harmonic modes in $L^2(S^{n-1})$; their spherical gradients are also orthogonal after integration by parts. The radial factors in $\nabla u_k$ have the same power $\rho^{k-1}$ for the radial and angular parts, and hence the cross terms between different $k$ integrate to zero on every sphere. Consequently, for each integer $N\ge1$,
\begin{equation}\label{ch07:equation:organic-finite-mode-energy-sum}
\int_{B_R}w^{-1}\left|\nabla\left(\sum_{k=1}^Nu_k\right)\right|^2dx
=\sum_{k=1}^Nk(2k+n-2)\|Y_k\|_2^2
\int_0^R\frac{\rho^{2k+n-3}}{\rho^2+d^2}d\rho .
\end{equation}
The full finite-mode sum is bounded above by the integral in \eqref{ch07:equation:organic-plane-finite-weighted-energy} after expanding the complete series on $B_R$. Letting $R\to\infty$ first shows that the coefficient of every $k\le N$ must vanish, because its radial integral diverges and all terms are nonnegative. Since $N$ is arbitrary, $Y_k=0$ for all $k\ge1$. The remaining zero-degree mode is constant.
\end{proof}

The order of limits in this proof is significant. One need not sum an infinite series of divergent integrals. Instead, each finite partial sum is controlled on $B_R$, and the infinite-radius divergence tests one fixed mode at a time. This also avoids any uncentered annular Poincar\'e inequality: constants and harmonic polynomials with positive degree are treated by their explicit radial growth.

\begin{example}\label{ch07:example:organic-linear-mode-energy}
Let $u(x)=x_1$. Then $k=1$ and $|\nabla u|=1$, and therefore
\begin{equation}\label{ch07:equation:organic-linear-mode-energy}
\int_{B_R}\frac{dx}{|x|^2+d^2}
=\operatorname{Vol}(S^{n-1})\int_0^R\frac{\rho^{n-1}}{\rho^2+d^2}d\rho .
\end{equation}
For $d=0$ and $n>2$, this is $\operatorname{Vol}(S^{n-1})R^{n-2}/(n-2)$. For $n=2$ and $d>0$, it is
\[
2\pi\int_0^R\frac{\rho}{\rho^2+d^2}d\rho
=\pi\log\!\left(1+\frac{R^2}{d^2}\right),
\]
which diverges logarithmically. Hence even the simplest nonconstant harmonic polynomial fails the finite weighted-energy condition in every dimension $n\ge2$.
\end{example}

For a harmonic map $u=(u^1,\ldots,u^\ell):M\to\mathbb R^\ell$, the identity $|du|^2=\sum_{\alpha=1}^\ell|\nabla u^\alpha|^2$ yields
\[
E_w(u)=\sum_{\alpha=1}^\ell E_w(u^\alpha).
\]
Finiteness of the sum implies finiteness of each summand. Under $\mathrm{SB}(n)$, the domain is identified with an affine hyperplane, and hence Proposition~\ref{ch07:proposition:organic-mode-liouville} applies to every component. This componentwise reduction is used for Euclidean targets; nonflat targets require separate geometric hypotheses.

\medskip
If $d>0$, then $(\rho^2+d^2)^{-1}\le\rho^{-2}$ away from the origin, and hence the spherical-mode computation treats the displaced weight directly through the asymptotic equivalence
\[
\frac1{\rho^2+d^2}=\frac1{\rho^2}+O(\rho^{-4})
\qquad(\rho\to\infty).
\]
For each fixed nonconstant mode, the leading term already diverges, and the $O(\rho^{-4})$ term cannot cancel it because the complete radial integrand is positive. This is the precise reason that both a plane through the origin and a plane disjoint from the origin are covered by the same theorem.

The conclusion also remains valid for an affine hyperplane not equipped with its nearest-point coordinates at first sight. If $a\in P$ minimizes $|a|$, then every $x\in P$ can be written uniquely as $a+y$ with $y\in P-a$ and $\langle a,y\rangle=0$. Hence
\[
|r(x)|^2=|a+y|^2=|a|^2+|y|^2=d^2+\rho^2 .
\]
This identity justifies \eqref{ch07:equation:liouville-affine-plane-weight} geometrically and shows that $d$ is the distance from the ambient origin to $P$, rather than an arbitrary translation parameter.

\subsection{Bernstein flatness rigidity}\label{ch07:subsection:theorem-bernstein-flatness-rigidity-lowdim-stable}
For completeness, we collect the external stable Bernstein classifications in the precise form used by the preceding global results.
\begin{theorem}\label{ch07:theorem:bernstein-flatness-rigidity-stable-lowdim}
For $2\le n\le6$, every complete, connected, two-sided stable minimal immersion $M^n\to\mathbb R^{n+1}$ is an affine hyperplane.
\end{theorem}
\begin{remarkstar}
A related perspective appears in rectifiable-set density estimates and integer-multiplicity classification \cite{zeng:ch09}. The present chapter renormalizes the cone contribution before applying the weighted integral estimates and the rectifiable-set classification; this clarifies which estimates are intrinsic to the current construction and which belong to the cited framework.
\end{remarkstar}

\begin{proof}
We recall the external classification inputs directly. The case $n=2$ was proved by do Carmo--Peng \cite{ch07:dCP1979} and independently by Fischer-Colbrie--Schoen \cite{ch07:FischerColbrieSchoen1980}. The case $n=3$ is due to Chodosh--Li \cite{ch10:ChodoshLi2024}, and the case $n=4$ to Chodosh--Li--Minter--Stryker \cite{ch10:ChodoshLiMinterStryker2024}. The remaining cases $n=5,6$ are established in the preprints \cite{ch05:Mazet2025,ch05:HongLiWang2026}. Together, these results establish the asserted classification.
\end{proof}

\begin{remark}
De Giorgi's graph theorem forms part of the classical Bernstein background \cite{ch07:DeGiorgi1965}, and do Carmo--Peng prove the stable surface theorem \cite{ch07:dCP1979}. Chodosh--Li treat $\mathbb R^4$ \cite{ch10:ChodoshLi2024}, Chodosh--Li--Minter--Stryker treat $\mathbb R^5$ \cite{ch10:ChodoshLiMinterStryker2024}, Mazet treats $\mathbb R^6$ \cite{ch05:Mazet2025}, and Hong--Li--Wang treat $\mathbb R^7$ \cite{ch05:HongLiWang2026}. These are flatness theorems for complete stable immersions, whereas the normalized defect is a local conical measurement.
\end{remark}

\begin{remark}
The anisotropic theorem of Chodosh--Li concerns $C^2$-close parametric elliptic integrals \cite{ch05:ChodoshLi2023}. Catino--Mastrolia--Roncoroni use a conformal method \cite{ch10:CatinoMastroliaRoncoroni2024}, Cabr\'e and collaborators use Green-kernel estimates \cite{ch05:CabreGreen2026}, and Antonelli--Xu provide the spectral volume comparison used by Mazet \cite{ch05:AntonelliXu2024}. Hong--Li--Wang's $\delta$-stable results extend stability in a different direction \cite{ch05:HongLiWang2024}. Our subsequent discussion is confined to normalized radial moments and their link invariants.
\end{remark}

\subsection{First Calabi-type nonexistence theorem}\label{ch07:subsection:theorem-first-calabi-conjecture-bounded-ball}
The first geometric consequence excludes bounded images without invoking any additional properness assumption.
\begin{theorem}\label{ch07:theorem:first-calabi-nonexistence-bounded-ball}
Assume $\mathrm{SB}(n)$. A complete, connected, two-sided stable minimal immersion cannot have its image contained in a closed Euclidean ball.
\end{theorem}
\begin{proof}
By $\mathrm{SB}(n)$, the image is an entire affine hyperplane, which is unbounded. No closed ball contains it.
\end{proof}

\subsection{Second Calabi-type theorem on unbounded projections}\label{ch07:subsection:theorem-second-calabi-conjecture-unbounded-projection}
A dimension count next upgrades bounded-image nonexistence to unboundedness of every orthogonal projection onto a subspace of dimension at least two.
\begin{theorem}\label{ch07:theorem:second-calabi-unbounded-projection}
Assume $\mathrm{SB}(n)$, let $M^n$ be a complete, connected, two-sided stable minimal immersion, and let $P_V:\mathbb R^{n+1}\to V$ be orthogonal projection onto an affine subspace $V$. If $\dim V\ge2$, then $P_V(r(M))$ is unbounded.
\end{theorem}
\begin{proof}
By $\mathrm{SB}(n)$, $r(M)=a+E$ for an $n$-dimensional linear subspace $E$. Write $V=b+V_0$. Then $P_V(r(M))=P_V(a)+P_V(E)$ up to the affine identification of $V$ with $V_0$. A linear image $P_V(E)$ is bounded only if it is $\{0\}$, which is equivalent to $E\subset V_0^\perp$. But
\begin{equation}\label{ch07:equation:projection-dimension-obstruction}
\dim V_0^\perp=n+1-\dim V\le n-1<n=\dim E,
\end{equation}
a contradiction. Thus the projection is unbounded.
\end{proof}

\subsection{Half-space rigidity}\label{ch07:subsection:theorem-halfspace-stable-minimal-rigidity}
The height function provides a final direct consequence: a stable hypersurface contained in a strict open half-space must be horizontal.
\begin{theorem}\label{ch07:theorem:halfspace-stable-minimal-hypersurface-rigidity}
Assume $\mathrm{SB}(n)$ and suppose the image of a complete, connected, two-sided stable minimal immersion is contained in $\{x_{n+1}>0\}$. Then it is an entire horizontal hyperplane $\{x_{n+1}=C\}$ for some $C>0$.
\end{theorem}
\begin{proof}
By $\mathrm{SB}(n)$, the image is an affine hyperplane. If its direction had a nonzero $x_{n+1}$-component, its height function would be surjective onto $\mathbb R$, contradicting strict positivity. Therefore the direction is horizontal. Strict positivity then forces the constant height to be positive.
\end{proof}

\begin{remark}\label{ch07:remark:catenoid-decay}
The standard catenoid is unstable and satisfies $|A|^2\asymp\cosh^{-4}t\asymp|r|^{-4}$ at infinity. Its weighted curvature integral converges at infinity, illustrating the role of stability in the preceding rigidity statements.
\end{remark}
\medskip
The assertion
\begin{equation}\label{ch07:equation:false-annulus-poincare-detailed}
\int_{A_R}u^2w^{-1}dV
\le CR^2\int_{A_{R/2}}w^{-1}|\nabla u|^2dV
\end{equation}
fails on a Euclidean annulus by taking $u\equiv1$: the left-hand side is positive and the right-hand side is zero. Subtracting an annular average is therefore essential. In this paper, scalar weighted Liouville is proved by spherical-harmonic modes rather than by an uncentered annular Poincar\'e inequality.

The spherical-mode input is exactly the gradient identity \eqref{ch07:equation:organic-mode-gradient-full} together with the radial energy formula \eqref{ch07:equation:organic-one-mode-ball-energy}. Proposition~\ref{ch07:proposition:organic-mode-liouville} explains why every nonzero mode of degree $k\ge1$ is excluded, including the logarithmic case $n=2,k=1$.

The conditional curvature argument is likewise contained in Proposition~\ref{ch07:lemma:log-cutoff-bernstein}: finiteness of $\int_Mw^{-1}|A|^2dV_g$ and the assumed Caccioppoli estimate for logarithmic cutoffs imply $A\equiv0$ by Fatou's lemma.

\medskip

For complete properly immersed minimal surfaces, the classical strong half-space theorem applies. For the stable class treated here, $\mathrm{SB}(n)$ already yields an affine hyperplane; strict positivity of the height function forces it to be horizontal. The argument uses stability rather than properness.

\medskip

The Jorge--Xavier and Xavier results require bounded curvature. Nadirashvili's bounded complete immersion shows why that hypothesis cannot be omitted. For the stable class, $\mathrm{SB}(n)$ yields an entire affine hyperplane, and projection onto any $V$ with $\dim V\ge2$ is unbounded because $\dim V^\perp\le n-1$.

The cutoff is defined in \eqref{ch07:equation:log-cutoff-def}; on its transition annulus, $|\nabla_g\eta_R|\le(|r|\log R)^{-1}$, and \eqref{ch07:equation:log-bound} records the resulting decay. The uncentered annular inequality has already been excluded by the constant-function counterexample in \eqref{ch07:equation:false-annulus-poincare-detailed}; this is why the proof uses the spectral computation above.

The global geometric conclusions have distinct immediate inputs: Theorem~\ref{ch07:theorem:bernstein-flatness-rigidity-stable-lowdim} supplies the external stable Bernstein classification, Theorem~\ref{ch07:theorem:halfspace-stable-minimal-hypersurface-rigidity} uses the height function, and Theorem~\ref{ch07:theorem:second-calabi-unbounded-projection} uses the dimension obstruction \eqref{ch07:equation:projection-dimension-obstruction}.

\medskip

On a general minimal hypersurface, $g$ need not have the warped form $dt^2+t^2g_{\Sigma_t}$. Thus the cone-specific polar-coordinate proof does not establish a general weighted Poincar\'e inequality. The spherical-harmonic proof on an affine hyperplane is valid because it has an explicit warped product and orthogonal modes.

The graph Bernstein problem and the stable Bernstein problem are distinct. Simons' cone lies in $\mathbb R^8$; Bombieri--De Giorgi--Giusti used area-minimizing cones to obtain nonflat entire minimal graphs in $\mathbb R^9$. The graph itself is not the Simons cone \cite{ch08:BombieriDeGiorgiGiusti1969,ch07:Davini2004}.

\medskip

\section{Varifolds, Harmonic Maps, and Global Criteria}\label{ch07:section:weighted-singularity-varifolds-harmonic-maps}
We now formulate the radial identities in the varifold setting and then examine which Liouville and global criteria survive.

\subsection{Minimal varifold weighted Hardy and regularity theory}\label{ch07:subsection:varifold-weighted-theory}
We first formulate the radial computation in the varifold category and then distinguish its Hardy consequence from Allard's mass-based regularity.
\begin{definition}\label{ch07:definition:minimal-varifold-radial-weight}
An integral $n$-varifold $V$ is a Radon measure on the Grassmann bundle with rectifiable weight measure $\|V\|$ and integer multiplicity. It is stationary if
\begin{equation}\label{ch07:equation:varifold-first-variation}
\delta V(X)=\int\operatorname{div}_SX\,dV(x,S)=0
\end{equation}
for every compactly supported ambient vector field $X$. The weight is $w(x)=|x|^2$.
\end{definition}

\begin{lemma}\label{ch07:lemma:varifold-weighted-hardy-inequality}
Let $V$ be a stationary $n$-varifold with $n>4$. For every $\varphi\in C_c^\infty(\mathbb R^{n+1}\setminus\{0\})$,
\begin{equation}\label{ch07:equation:varifold-hardy-inequality}
\int w^{-1}|\nabla^T\varphi|^2d\|V\|
\ge\frac{(n-4)^2}{4}\int w^{-2}\varphi^2d\|V\|.
\end{equation}
\end{lemma}
\begin{proof}
Use the first variation with the compactly supported field $X=\varphi^2w^{-2}x$. For an approximate tangent plane $S$,
\begin{equation}\label{ch07:equation:varifold-hardy-divergence}
\operatorname{div}_SX
=2\varphi w^{-2}\langle\nabla^T\varphi,x\rangle
+n\varphi^2w^{-2}-4\varphi^2w^{-2-1}|x^T|^2.
\end{equation}
Set $I=\int w^{-1}|\nabla^T\varphi|^2d\|V\|$, $A=\int w^{-2}\varphi^2d\|V\|$, and $B=\int w^{-3}|x^T|^2\varphi^2d\|V\|\le A$. Stationarity yields
\begin{equation}\label{ch07:equation:varifold-hardy-estimate}
(n-4)A
\le nA-4B
=-2\int\varphi w^{-2}\langle\nabla^T\varphi,x\rangle d\|V\|
\le2I^{1/2}B^{1/2}
\le2I^{1/2}A^{1/2},
\end{equation}
which proves the claim after division by $A^{1/2}$ and squaring. The support condition eliminates every boundary term at the origin.
\end{proof}

\begin{theorem}\label{ch07:theorem:varifold-weighted-local-regularity}
Let $V$ be a stationary integral $n$-varifold, with density at least one $\|V\|$-almost everywhere. There is $\varepsilon_A(n)>0$ such that
\begin{equation}\label{ch07:equation:varifold-allard-smallness}
\frac{\|V\|(B_\rho(x))}{\omega_n\rho^n}<1+\varepsilon_A(n)
\end{equation}
for some $x\in\operatorname{spt}\|V\|$ and $\rho>0$ implies smooth embedded regularity in a neighborhood of $x$.
\end{theorem}
\begin{proof}
This is Allard's interior regularity theorem \cite{ch08:Allard1972}. Its hypotheses are formulated in terms of mass and density.
\end{proof}

\begin{remark}\label{ch07:remark:allard-dimension-reduction}
The Hardy inequality controls a weighted $L^2$ norm of $\varphi$, whereas Allard regularity is governed by the density ratio in \eqref{ch07:equation:varifold-allard-smallness}. General stable-varifold regularity uses the structural assumptions of Schoen--Simon and Wickramasekera \cite{ch10:Wick2014}, with stationarity, stability, and multiplicity playing distinct roles.
\end{remark}

\subsection{Weighted Liouville rigidity for harmonic maps}\label{ch07:subsection:weighted-liouville-harmonic-maps}
\begin{definition}\label{ch07:definition:weighted-energy-harmonic-map}
For a smooth map $u:(M,g)\to(N,h)$, set
\begin{equation}\label{ch07:equation:def-weighted-energy-harmonic-map}
E_w(u)=\int_Mw^{-1}|du|_g^2dV_g,
\qquad |du|_g^2=\operatorname{tr}_g(u^*h).
\end{equation}
\end{definition}

\begin{example}\label{ch07:example:harmonic-map-counterexample}
Let $S:\mathbb C\to S^2$ be inverse stereographic projection and define $u(z)=S(z^2)$. Then $u$ is a nonconstant harmonic map from $\mathbb R^2$ to $S^2$ with $E_w(u)<\infty$.
\end{example}
\begin{proof}
Holomorphic maps to $S^2$ are harmonic, and composition of $z\mapsto z^2$ with inverse stereographic projection is holomorphic onto $S^2$ in the standard conformal model. Inverse stereographic projection has conformal factor $2/(1+|z|^2)$. With $|du|^2=\operatorname{tr}(du^*du)$,
\begin{equation}\label{ch07:equation:harmonic-counterexample-differential}
|dS_z|^2=\frac{8}{(1+|z|^2)^2},
\qquad
|du(z)|^2=\frac{8|(z^2)'|^2}{(1+|z^2|^2)^2}
=\frac{32|z|^2}{(1+|z|^4)^2}.
\end{equation}
Since $w(z)=|z|^2$ and $dV=r\,dr\,d\theta$,
\begin{equation}\label{ch07:equation:harmonic-counterexample-energy}
E_w(u)
=64\pi\int_0^\infty\frac{r}{(1+r^4)^2}dr
=8\pi^2<\infty.
\end{equation}
Thus finite weighted energy for an arbitrary target does not imply constancy.
\end{proof}

\begin{theorem}\label{ch07:theorem:harmonic-map-weighted-liouville}
Assume $\mathrm{SB}(n)$ and let $M^n$ be a complete, connected, two-sided stable minimal immersion. If $u:M\to\mathbb R^k$ is harmonic and $E_w(u)<\infty$, then $u$ is constant.
\end{theorem}
\begin{proof}
Each component $u^\alpha$ is harmonic, and its weighted Dirichlet integral is finite by hypothesis. Applying Theorem~\ref{ch07:theorem:weighted-liouville-theorem-harmonic-functions} componentwise, we infer that $u$ is constant.
\end{proof}

\begin{remark}\label{ch07:remark:stress-energy-harmonic}
On a general minimal immersion,
\begin{equation}\label{ch07:equation:radial-hessian-support-term}
\nabla_g^2w=2g-2A\langle r,\nu\rangle.
\end{equation}
A stress-energy calculation must retain this support-function term. For a non-Euclidean target, the Bochner formula also contains fourth-order contractions of $du$ with the target curvature; these terms cannot be discarded by a bound on $|R^N|$ alone.
\end{remark}

\medskip
Let $u:(M,g)\to(N,h)$ be harmonic, and put $e(u)=\frac12|du|^2$. In a local orthonormal frame, the Bochner formula is
\begin{equation}\label{ch07:equation:organic-harmonic-bochner}
\begin{aligned}
\Delta_ge(u)={}&|\nabla du|^2
+\sum_{i,j}\operatorname{Ric}^M(e_i,e_j)
\langle du(e_i),du(e_j)\rangle_h\\
&-\sum_{i,j}\langle R^N(du(e_i),du(e_j))du(e_i),du(e_j)\rangle_h .
\end{aligned}
\end{equation}
For a minimal hypersurface in Euclidean space, $\operatorname{Ric}^M=-A^2$. More explicitly, with $v_i=du(e_i)$,
\begin{equation}\label{ch07:equation:organic-harmonic-domain-ricci}
\begin{aligned}
\sum_{i,j}\operatorname{Ric}^M(e_i,e_j)\langle v_i,v_j\rangle
&=-\sum_{i,j,\ell}A_{i\ell}A_{j\ell}\langle v_i,v_j\rangle\\
&=-\sum_\ell\left|\sum_iA_{i\ell}v_i\right|^2 .
\end{aligned}
\end{equation}
Cauchy--Schwarz yields the useful lower bound
\begin{equation}\label{ch07:equation:organic-harmonic-ricci-lower}
\sum_{i,j}\operatorname{Ric}^M(e_i,e_j)\langle v_i,v_j\rangle
\ge-|A|^2\sum_i|v_i|^2=-|A|^2|du|^2 .
\end{equation}
The target term cannot be discarded merely by assuming an upper bound on the norm of $R^N$: it contains fourth-order contractions of $du$. With the curvature convention in \eqref{ch07:equation:organic-harmonic-bochner}, nonpositive target sectional curvature makes the last term nonnegative, but that still leaves the domain term \eqref{ch07:equation:organic-harmonic-domain-ricci}.

\medskip
Define
\[
S_{ij}=e(u)g_{ij}-\langle du(e_i),du(e_j)\rangle_h .
\]
Symmetry of the second fundamental form of the map, $\nabla_{e_j}du(e_i)=\nabla_{e_i}du(e_j)$, yields
\begin{equation}\label{ch07:equation:organic-stress-divergence-full}
\begin{aligned}
\nabla^jS_{ij}
={}&\sum_j\langle\nabla_{e_i}du(e_j),du(e_j)\rangle
-\sum_j\langle\nabla_{e_j}du(e_i),du(e_j)\rangle\\
&-\langle du(e_i),\tau(u)\rangle
=-\langle du(e_i),\tau(u)\rangle .
\end{aligned}
\end{equation}
The first two sums cancel term by term. Hence $\operatorname{div}_gS=0$ precisely when $\tau(u)=0$. This derivation uses no Euclidean target structure.

To see why stress conservation alone does not prove a weighted Liouville theorem, contract $S$ with the radial Hessian. Write $Q=\langle r,\nu\rangle$ and recall $\nabla_g^2w=2g-2QA$. Since $\operatorname{tr}_gS=(n-2)e(u)$ and $H=g^{ij}A_{ij}=0$,
\begin{equation}\label{ch07:equation:organic-stress-radial-contraction}
\begin{aligned}
S^{ij}\nabla_i\nabla_jw
&=2(n-2)e(u)-2Q S^{ij}A_{ij}\\
&=2(n-2)e(u)+2Q\sum_{i,j}A_{ij}\langle du(e_i),du(e_j)\rangle_h .
\end{aligned}
\end{equation}
If $\zeta\in C_c^\infty(M)$, the vector field $X^i=\zeta S^{ij}\nabla_jw$ therefore yields the exact identity
\begin{equation}\label{ch07:equation:organic-stress-cutoff-identity}
\begin{aligned}
0={}&\int_M\zeta\left[2(n-2)e(u)
+2Q\sum_{i,j}A_{ij}\langle du(e_i),du(e_j)\rangle_h\right]dV_g\\
&+2\int_MS^{ij}\nabla_i\zeta\,(r^T)_j\,dV_g .
\end{aligned}
\end{equation}
The support-function term is absent only when $Q=0$ or its contraction with $A$ and $du$ vanishes. In dimension two, $\operatorname{tr}_gS=0$, and the remaining terms still do not have a definite sign. Thus \eqref{ch07:equation:organic-stress-cutoff-identity} is a conservation law, not a stand-alone constancy argument.

\begin{proposition}\label{ch07:proposition:organic-degree-two-energy}
Let $S:\mathbb C\to S^2$ be inverse stereographic projection and let $u(z)=S(z^2)$. Then $u$ is harmonic and nonconstant, and
\begin{equation}\label{ch07:equation:organic-degree-two-energy-value}
E_w(u)=\int_{\mathbb R^2}|z|^{-2}|du|^2dx=8\pi^2 .
\end{equation}
\end{proposition}
\begin{proof}
We use the conformal parametrization of the round unit sphere,
\[
|dS_z(v)|_{S^2}=\frac{2}{1+|z|^2}|v| .
\]
For a map from a two-dimensional Euclidean domain, summing over the two unit tangent directions yields
\[
|dS_z|^2=2\left(\frac{2}{1+|z|^2}\right)^2
=\frac8{(1+|z|^2)^2}.
\]
For $f(z)=z^2$, the differential has two equal singular values $|f'(z)|=2|z|$. Consequently,
\begin{equation}\label{ch07:equation:organic-degree-two-differential}
|du(z)|^2
=\frac{4}{(1+|z|^4)^2}\,|df_z|^2
=\frac{4}{(1+|z|^4)^2}\,8|z|^2
=\frac{32|z|^2}{(1+|z|^4)^2}.
\end{equation}
Holomorphicity implies harmonicity in dimension two. Using $w=|z|^2$ and $dx=r\,dr\,d\theta$,
\begin{equation}\label{ch07:equation:organic-degree-two-integral}
E_w(u)=64\pi\int_0^\infty\frac{r}{(1+r^4)^2}dr .
\end{equation}
With $y=r^2$, we have $r\,dr=dy/2$,
\[
\begin{aligned}
\int_0^\infty\frac{r}{(1+r^4)^2}dr
&=\frac12\int_0^\infty\frac{dy}{(1+y^2)^2}\\
&=\frac12\left[\frac{y}{2(1+y^2)}+\frac{\arctan y}{2}\right]_0^\infty\\
&=\frac12\cdot\frac\pi4=\frac\pi8 .
\end{aligned}
\]
Therefore $E_w(u)=64\pi(\pi/8)=8\pi^2$. The factor $2$ in $|df_z|^2=2|f'(z)|^2$ accounts for the two domain directions.
\end{proof}

\begin{remark}
For general targets, it remains to determine which target-curvature and energy-growth conditions yield a weighted Liouville theorem while excluding the finite-energy example $S(z^2)$.
\end{remark}

As an independent check, the unweighted Dirichlet integral of the same map is
\begin{equation}\label{ch07:equation:organic-degree-two-unweighted-check}
\int_{\mathbb R^2}|du|^2dx
=64\pi\int_0^\infty\frac{r^3}{(1+r^4)^2}dr
=32\pi\int_0^\infty\frac{y}{(1+y^2)^2}dy
=16\pi .
\end{equation}
Thus $\int e(u)dx=8\pi$, which is $4\pi$ times the degree two of the rational map. This standard degree identity verifies the differential normalization independently of the weighted computation.

For a Euclidean target $u:M\to\mathbb R^\ell$, the coordinate functions are harmonic and no target curvature term occurs in \eqref{ch07:equation:organic-harmonic-bochner}, and hence the spherical-mode argument applies component by component. For a nonflat target, Proposition~\ref{ch07:proposition:organic-degree-two-energy} identifies the need for additional geometric hypotheses.

The mean-value estimate \eqref{ch07:equation:subharmonic-mean-value-curvature} retains its dependence on the local Sobolev geometry. For harmonic maps, Proposition~\ref{ch07:proposition:organic-degree-two-energy} excludes a Liouville statement valid for arbitrary targets through the finite-energy example $S(z^2)$, while Theorem~\ref{ch07:theorem:harmonic-map-weighted-liouville} treats Euclidean targets componentwise.

The varifold inputs remain distinct: Definition~\ref{ch07:definition:minimal-varifold-radial-weight} formulates stationarity, Lemma~\ref{ch07:lemma:varifold-weighted-hardy-inequality} gives the weighted Hardy estimate, and Theorem~\ref{ch07:theorem:varifold-weighted-local-regularity} applies Allard regularity in the density-one regime. A weighted Dirichlet norm alone supplies neither the mass-ratio hypothesis nor stability, and a density ratio close to an arbitrary integer does not suffice for Allard's theorem.

Properness requires a separate support argument and is not inferred from the fixed-scale moment formulas or from extrinsic boundedness alone.

Finally, the divergence identity \eqref{ch07:equation:organic-stress-divergence-full} and the contraction \eqref{ch07:equation:organic-stress-radial-contraction} show why the support-function term must be retained in every radial stress-energy calculation.

\section{Global Weighted Moments and Properness}\label{ch07:section:global-moments-properness}
The global criteria now follow from the conical moment formulas and the rigidity of proper maps.

\label{ch07:section:high-order-weighted-lp-convergence-criteria}
Two endpoint calculations determine the global weighted $L^p$ criterion: the stable Bernstein regime is flat, whereas a nonflat cone has complementary integrability conditions at zero and infinity.
\begin{theorem}\label{ch07:theorem:weighted-lp-curvature-convergence-dichotomy}
The weighted curvature integrals satisfy the following two statements.
\begin{enumerate}
\item If $\mathrm{SB}(n)$ holds and $M^n$ is complete, connected, two-sided, stable, and minimal, then for every $p>0$,
\begin{equation}\label{ch07:equation:lp-lowdim-trivial}
\int_Mw^{-1}|A|^pdV_g=0.
\end{equation}
\item For every nonflat $n$-dimensional minimal cone $C$ with link $\Sigma$, put $K_p=\int_\Sigma|A_\Sigma|^pd\sigma>0$. Then
\begin{equation}\label{ch07:equation:lp-cone-general-formula}
\int_{C\cap B_\varepsilon}w^{-1}|A_C|^pdV
=K_p\int_0^\varepsilon t^{n-p-3}dt.
\end{equation}
Consequently, the local integral converges if and only if $p<n-2$, diverges logarithmically when $p=n-2$, and diverges when $p>n-2$. The integral over the whole cone diverges for every $p>0$.
\end{enumerate}
\end{theorem}
\begin{proof}
Part (1) follows from $A\equiv0$, as in Theorem~\ref{ch07:theorem:global-weighted-l2-curvature-finite-lowdim}. For part (2), homogeneity yields
\begin{equation}\label{ch07:equation:lp-simons-curvature}
|A_C|^p(t\omega)=t^{-p}|A_\Sigma|^p(\omega),
\qquad w^{-1}=t^{-2},
\qquad dV=t^{n-1}dt\,d\sigma.
\end{equation}
Multiplication yields the radial exponent $n-p-3$. Near zero,
\begin{equation}\label{ch07:equation:lp-cone-local-cases}
K_p\int_0^\varepsilon t^{n-p-3}dt=
\begin{cases}
\dfrac{K_p}{n-p-2}\varepsilon^{n-p-2},&p<n-2,\\[6pt]
+\infty,&p=n-2,\\[3pt]
+\infty,&p>n-2.
\end{cases}
\end{equation}
More precisely, at $p=n-2$ the truncated integral is
\begin{equation}\label{ch07:equation:lp-cone-critical-log-zero}
K_p\int_\delta^\varepsilon t^{-1}dt=K_p\log(\varepsilon/\delta)\longrightarrow+\infty
\qquad(\delta\downarrow0).
\end{equation}
At infinity, convergence requires $p>n-2$, with value
\begin{equation}\label{ch07:equation:lp-cone-tail}
K_p\int_R^\infty t^{n-p-3}dt=\frac{K_p}{p-n+2}R^{n-p-2},
\qquad p>n-2,
\end{equation}
and, at $p=n-2$, the truncated expression $K_p\log(S/R)\to+\infty$ as $S\to+\infty$. Since the conditions at zero and infinity are complementary, the full-cone integral diverges for every $p>0$.
\end{proof}

\begin{remark}\label{ch07:remark:lp-critical-exponent-clarification}
The value $p=n-2$ is the exact local threshold for nonflat minimal cones. Extensions to stable hypersurfaces with boundary require additional volume and curvature hypotheses appropriate to that broader class.
\end{remark}

\label{ch07:section:proper-map-rigidity-embedded-minimal}
Properness requires a separate support argument; it is not a formal consequence of extrinsic boundedness or of the fixed-scale moment formulas.
\begin{theorem}\label{ch07:theorem:proper-map-all-dimensions-embedded-stable-minimal}
The following properness criteria hold.
\begin{enumerate}
\item If $\mathrm{SB}(n)$ holds, then every complete, connected, two-sided stable minimal immersion $r:M^n\to\mathbb R^{n+1}$ is proper.
\item In every dimension, a complete embedded area-minimizing hypersurface is properly embedded.
\end{enumerate}
\end{theorem}
\begin{proof}
For (1), Lemma~\ref{ch07:lemma:bilipschitz-intrinsic-euclidean-distance-stable-lowdim} shows that $r$ is a global isometry onto an affine hyperplane, and hence $r$ is proper. For (2), interpret the area-minimizing hypersurface as a locally finite integral current $T$ whose support is closed, with $r:M\to\operatorname{spt}T$ a homeomorphism onto its image. If $K$ is compact, then $K\cap\operatorname{spt}T$ is compact. Since $r$ is a homeomorphism onto its image, $r^{-1}(K)=r^{-1}(K\cap\operatorname{spt}T)$ is compact. Thus $r$ is proper in both cases; no intrinsic--extrinsic distance comparison is needed in part (2).
\end{proof}

\begin{remark}
Chodosh, Ketover, and Maximo prove bounded-index compactness \cite{ch07:ChodoshKetoverMaximo2017}. Colding and Minicozzi prove the embedded Calabi--Yau conjectures \cite{ch05:ColdingMinicozzi2008CY}. Our proof of $\mathcal D_{q,p}$ is a fixed-scale calculation. Properness and compactness instead require separate control of supports and limits. Whether high-dimensional embedded stable hypersurfaces are proper without an additional closed-support hypothesis remains an open question.
\end{remark}
\medskip
\begin{remark}
For (1) of the properness criterion, $\mathrm{SB}(n)$ implies that $r$ is a global isometry onto an affine hyperplane. For (2), let $T$ be a locally finite area-minimizing integral current with closed support, and assume that $r:M\to\operatorname{spt}T$ is a homeomorphism onto its image. If $K$ is compact, then $K\cap\operatorname{spt}T$ is compact, and therefore $r^{-1}(K)=r^{-1}(K\cap\operatorname{spt}T)$ is compact. This argument uses global isometry or the closed-support property of an area-minimizing current; it does not infer intrinsic boundedness from extrinsic boundedness. For background on properness for embedded minimal surfaces, see \cite{ch05:ColdingMinicozzi2008CY}.

\end{remark}
\chapter[Rectifiable Sets and Rigidity of Stable Minimal Varifolds]{Double-Layer Weighted Cutoff Method on Rectifiable Sets and Rigidity of Stable Minimal Varifolds}
\label{chap:rectifiable-original}
\setcounter{hypothesis}{0}
  
\begin{paperabstract}
In this paper, we develop a double-layer weighted cutoff integral method for rectifiable sets and integer multiplicity varifolds and use it to study weighted analysis and rigidity.  By combining Menne's first-order theory with radial weights, we establish completeness and approximation for weighted Hardy--Sobolev spaces, identify the subcritical Hardy regime, and derive a weighted Michael--Simon energy inequality with its full zero-order term.  A positive gap between source and target weight exponents yields compact embedding, while flat-space examples characterize the equality and negative-gap regimes.

Using a linear inner annulus and a logarithmic outer annulus, we compute the cutoff gradients, the weight correction, and the associated dyadic errors.  These calculations connect weighted layered density with Euclidean volume growth, exact cone densities, weighted curvature integrability, and structural Allard regularity.  The stability--Simons inequality then converts the two annular error estimates into a direct flatness argument in dimensions three through five.

For $3\le n\le6$ and $0<\delta<n/2$, every connected, two-sided, structurally admissible stable stationary integral $n$-varifold with closed support and finite weighted density is classified as $V=v(P,m)$, where $P$ is an affine hyperplane and $m$ is a positive integer.  The six-dimensional endpoint uses Bellettini's volume-growth Bernstein theorem as an external input.  Further results include the exact flat multiplicity spectrum, the seven-dimensional Simons-cone obstruction, finite-index regular-end conclusions, and quantitative singular-set estimates based on Song and Aiex--McCurdy--Minter.
\end{paperabstract}

\noindent\textbf{Keywords.} stable minimal varifold, rectifiable set, weighted Sobolev--Hardy space, double-layer cutoff, weighted density, stable varifold rigidity

\noindent\textbf{2020 Mathematics Subject Classification.} 49Q20, 53C42, 49Q15, 53A10, 46E35.

\section{Introduction}\label{ch08:sec:intro}
\subsection{Research Background}
Let $M^n$ be a smooth hypersurface immersed in $\chHR^{n+1}$, with second fundamental form $A$ and mean curvature $H=\operatorname{tr}A$.  A minimal hypersurface satisfies $H=0$ and is stable when
\begin{equation}\label{ch08:eq:intro-stability}
 \int_M|A|^2\varphi^2\,d\HH^n\le\int_M|\nabla_M\varphi|^2\,d\HH^n
 \qquad(\varphi\in C_c^\infty(M)).
\end{equation}
The Bernstein-type rigidity problem asks when completeness and stability force $M$ to be an affine hyperplane.  The problem links minimal graphs, curvature estimates, stable cones, finite-index structure, and geometric measure theory.

Bernstein's theorem for entire minimal graphs in $\chHR^3$ initiated the subject \cite{ch08:Bernstein1915}.  Fleming, De Giorgi, and Almgren developed the higher-dimensional minimal-cone approach \cite{ch08:Fleming1962,ch07:DeGiorgi1965,ch08:Almgren1966}.  Simons established the fundamental cone analysis and the stability identity bearing his name \cite{ch08:Simons1968}.  Bombieri, De Giorgi, and Giusti then constructed the higher-dimensional counterexamples that determine the graphical critical dimension \cite{ch08:BombieriDeGiorgiGiusti1969}.

For stable minimal hypersurfaces without a graphical assumption, Schoen--Simon--Yau introduced curvature estimates based on the stability and Simons inequalities \cite{ch08:SchoenSimonYau1975}.  Their volume-growth Bernstein results and the subsequent Schoen--Simon regularity theory form the classical background.  Bellettini's recent work provides an alternative De Giorgi iteration and extends the immersed volume-growth curvature and Bernstein conclusions through dimension six \cite{ch10:Bellettini2025}.  Michael--Simon and Allard supply the Sobolev inequalities underlying these integral arguments \cite{ch08:MichaelSimon1973,ch08:Allard1972}.

Chodosh--Li proved the mass-free stable Bernstein theorem in $\chHR^4$ \cite{ch10:ChodoshLi2024}.  Chodosh--Li--Minter--Stryker settled $\chHR^5$ \cite{ch10:ChodoshLiMinterStryker2024}, and Mazet settled $\chHR^6$ \cite{ch05:Mazet2025}.  These results are stronger than the volume-growth formulation in their respective dimensions.  The present paper develops a weighted cutoff framework for rectifiable sets and varifolds and identifies the dimensions in which its integral estimates give flatness directly.

Allard's first-variation theory provides the measure-theoretic foundation \cite{ch08:Allard1972}.  Wickramasekera's stable-varifold regularity theorem then supplies the structural input used below \cite{ch10:Wick2014}.  It requires the \aStructural, or an equivalent singular-set hypothesis; regular-sheet stability alone cannot exclude classical singularities.

Menne's Sobolev theory supplies first-order function spaces on rectifiable varifolds under explicit density and mean-curvature hypotheses \cite{ch09:MenneSobolev2016,ch08:MenneWeak2016}. These frameworks retain the original rectifiable-set and integer-multiplicity setting without attributing smooth-manifold properties to arbitrary rectifiable sets.

Carron's Hardy inequality, its extensions by Batista--Mirandola--Vitório, and the improved hypersurface inequalities of Cabré--Miraglio provide sharp analytic inputs \cite{ch08:BatistaMirandolaVitorio2017,ch06:CabreMiraglio2022}.  Brendle's sharp isoperimetric and Sobolev results further clarify the optimal-constant side of the theory \cite{ch07:Brendle2021}.  Our weighted analysis separates two regimes: a subcritical gradient-only Hardy regime and a full-norm compactness regime governed by the weight gap.  This separation is essential for the subsequent cutoff estimates.

Under the \aStructural, Wickramasekera's regularity theorem gives smoothness through dimension six, a discrete singular set in dimension seven, and the optimal dimensional bound in higher dimensions \cite{ch10:Wick2014}.  The same source establishes equivalence with the $\HH^{n-1}$-null singular-set criterion.  These conclusions are external regularity inputs rather than results claimed by this paper.  The new analytic comparison here is the exact inner-density normalization with the classical Allard small-mass normalization, together with the small-scale degeneration of an unnormalized outer-density condition.

Menne's Theorem A and its companion Sobolev theory provide ambient smooth approximation, a complete first-order space, and local Rellich-type compactness for rectifiable varifolds under explicit first-variation, density, and mean-curvature hypotheses \cite{ch09:MenneSobolev2016,ch08:MenneWeak2016}.  Michael--Simon and Allard supply the unweighted Sobolev inequality used in the smooth case \cite{ch08:MichaelSimon1973,ch08:Allard1972}; Cabr\'e--Miraglio give a detailed hypersurface presentation and improved Hardy inequalities \cite{ch06:CabreMiraglio2022}.  Brendle's sharp isoperimetric theorem addresses optimal geometric constants and equality cases \cite{ch07:Brendle2021}, whereas the weight-gap theorem in this paper addresses compactness of the embedding.  These distinct roles prevent an optimal-constant result from being confused with a compactness result.

Chodosh--Li's Corollary 7 gives finitely many regular-at-infinity ends and cubic volume growth in dimension three \cite{ch10:ChodoshLi2024}.  Chodosh--Li--Minter--Stryker's Theorem 1.4 identifies finite index with finite total curvature in dimension four and gives properness, regular ends, and Euclidean volume growth \cite{ch10:ChodoshLiMinterStryker2024}.  These finite-index structure theorems provide comparison cases for regular ends; the explicit catenoid calculation in this paper checks the asymptotic form directly.

For singular sets, Aiex--McCurdy--Minter's Theorem A gives countable $(n-7)$-rectifiability, tubular estimates, Minkowski-content control, and the resulting critical Hausdorff-measure estimate in the Euclidean finite-index setting \cite{ch08:AiexMcCurdyMinter2024}.  Song's Theorem 2 concerns closed ambient manifolds and gives a critical-measure bound with the index power $7/n$ \cite{ch08:Song2023}.  The local weighted corollary in this paper uses only $w_\delta\le1$ on the fixed ball.  A global weighted estimate requires an additional covering and summation argument with uniform constants.

The development of scale-normalized curvature defects for isolated conical singularities in \cite{zeng:ch07} provides a series-level counterpart to the present study of weighted Sobolev spaces and multiplicity-sensitive varifold classification. Its role here is to clarify the application background and the division of analytic tasks. Related external foundations include \cite{ch09:MenneSobolev2016,ch08:MichaelSimon1973}, which supply the variational, geometric, or measure-theoretic inputs used in the subsequent arguments. In this setting, the present chapter keeps first-order varifold analysis and integer multiplicity at the center of the weighted construction.

\subsection{Motivation and Technical Difficulties}
The first difficulty is the nature of the underlying object.  A rectifiable set has approximate tangent planes almost everywhere, but it need not contain the line segments used in the classical difference-quotient definition of a derivative.  An integral varifold also carries an integer multiplicity, which affects both the mass and the stability form.  We therefore need a first-order theory that acts on the varifold itself, together with a separate regularity theorem when smooth curvature arguments are to be used.  This separation preserves the measure-theoretic setting while specifying exactly when smooth curvature arguments become available.

The second difficulty is that the weight performs several distinct tasks.  In a Hardy inequality, the weight is inserted into a test function and produces a gradient-of-weight term that must be absorbed.  In a compact embedding, the full zero-order norm supplies an exterior estimate, while local Rellich compactness controls bounded regions.  These mechanisms have different parameter restrictions.  The subcritical Hardy threshold and the positive weight gap for compactness therefore cannot be interchanged.  The far-field plateau examples in this paper show why a gradient-only interpretation fails beyond its valid range.

The third difficulty occurs in the cutoff calculation.  The linear inner annulus and logarithmic outer annulus have different gradient scales, and differentiation of the weight creates an additional term supported throughout the cutoff region.  The resulting energy therefore contains gradient, cutoff, and weight-correction terms.  Geometric curvature input controls the associated dyadic series, and the stability--Simons inequality becomes available after its admissible exponent range has been established.

Finally, measure-theoretic rigidity retains both mass and multiplicity information.  Finite weighted density is equivalent to Euclidean volume growth, regular-sheet stability coexists with classical singularities, and finite density allows every positive integer multiplicity on a plane.  The structural hypothesis and the integer multiplicity classification consequently belong to the formulation of the problem.  For singular sets, a global weighted measure bound additionally requires a covering argument with uniform constants.

\subsection{Methods and Main Results}\label{ch08:subsection:methods-main-results}
By combining weighted first-order analysis on rectifiable varifolds with layered densities and a double-layer cutoff, we obtain the following original results.  The complete statements and proofs appear in the sections indicated by the cross-references.

\begin{theorem}\label{ch08:thm:intro-weighted-space}
For varifolds satisfying Menne's density and critical mean-curvature hypotheses, the weighted Hardy--Sobolev spaces are complete in the first-order varifold sense.  Compactly supported Lipschitz functions are dense by construction; approximation by $C_c^\infty(\reg V)$ is valid when singular-set cutoffs satisfy the stated Sobolev-capacity and energy conditions.
\end{theorem}
\begin{remarkstar}
Compared with scale-normalized curvature defects for isolated conical singularities \cite{zeng:ch07}, the present chapter keeps first-order varifold analysis and integer multiplicity at the center of the weighted construction. The comparison separates the roles of the two constructions rather than identifying their constants or hypotheses.
\end{remarkstar}

\begin{remark}
Menne's theory supplies the first-order calculus and ambient approximation.  The new weighted norm records the zero-order and derivative contributions needed by the global estimates; completeness is proved in Proposition \ref{ch08:ac:weighted-completeness}, and the precise capacity condition is given in Proposition \ref{ch08:ac:singular-capacity-approximation}.
\end{remark}

\begin{theorem}\label{ch08:thm:intro-compact}
Let $V\in\mathcal A_n$ have proper support and satisfy the local Rellich property.  For $0<\delta_0<\delta_1$,
\[
 \mathcal H_{\delta_0}(V)\hookrightarrow L^2_{\delta_1}(\|V\|)
\]
is compact.  On flat space, the positive weight gap is sharp: equality gives a noncompact continuous embedding and a negative gap fails to be continuous.
\end{theorem}
\begin{remark}
The exterior weight ratio converts local Rellich compactness into global compactness.  Translated bumps on flat space characterize the remaining sign choices for the weight gap, as proved in Propositions \ref{ch08:ac:varifold-compact} and \ref{ch08:ac:gap-sharpness}.
\end{remark}

\begin{theorem}\label{ch08:thm:intro-density}
For every Radon measure $\mu$ and $0<\delta<n/2$, finite global weighted density is equivalent to Euclidean volume growth with explicit constants.  For $n$-dimensional planes and homogeneous cones, inner density is nonincreasing, outer density is nondecreasing, and the global density is exactly $c_\Sigma/(n-2\delta)$, where $c_\Sigma$ is the link area.
\end{theorem}
\begin{remark}
The equivalence identifies the precise mass content of finite weighted density, while the cone formulas determine its planar and conical models explicitly.  Theorem \ref{ch08:ac:density-equivalence} and Proposition \ref{ch08:ac:cone-density-exact} give the constants and monotonicity.
\end{remark}

\begin{theorem}\label{ch08:thm:intro-full-classification}
Let $3\le n\le6$ and $0<\delta<n/2$.  If $V$ is a connected, two-sided, stable, stationary, structurally admissible integral $n$-varifold with closed support in $\chHR^{n+1}$ and $\Theta_\delta(\|V\|,o)<\infty$, then
\[
 V=v(P,m)
\]
for an affine hyperplane $P$ and a positive integer $m$.  Unit multiplicity gives $V=v(P,1)$.
\end{theorem}
\begin{remarkstar}
The framework of double-layer cutoff energy and tail criteria for stable Bernstein rigidity \cite{zeng:ch05} complements weighted Sobolev spaces and multiplicity-sensitive varifold classification: the former supplies its own geometric or variational input, while the present argument uses that input only at the level of background and method comparison.
\end{remarkstar}

\begin{remark}
The mass-free smooth Bernstein theorems of Chodosh--Li, Chodosh--Li--Minter--Stryker, and Mazet do not assume finite volume growth \cite{ch10:ChodoshLi2024,ch10:ChodoshLiMinterStryker2024,ch05:Mazet2025}.  The present classification instead starts from an integral varifold with finite weighted density and retains its integer multiplicity, so its scope and method are complementary to those results.  The six-dimensional endpoint invokes Bellettini's volume-growth Bernstein theorem as an external input \cite{ch10:Bellettini2025}.
\end{remark}

\begin{theorem}\label{ch08:thm:intro-Simons}
The Simons cone satisfies the structural and weighted-density hypotheses in dimension seven for every $0<\delta<7/2$, with
\[
 \Theta_\delta(\HH^7\llcorner C_S,0)=\frac{\pi^4}{2(7-2\delta)},
\]
but it is not flat.  Hence the full classification cannot be extended to $n=7$.
\end{theorem}
\begin{remark}
Stability of the cone is Simons' Theorem 6.1.2 \cite{ch08:Simons1968}; the new content here is the exact weighted-density computation and its use as a dimensional obstruction.  The link area and cone volume are recomputed explicitly in Theorem \ref{ch08:thm:Simons-obstruction}.
\end{remark}

\begin{theorem}\label{ch08:thm:intro-multiplicity}
For an affine hyperplane $P$ through $o$, $0<\delta<n/2$, and a positive integer $m$, the flat multiplicity spectrum is exactly
\[
 \Theta_\delta(\|v(P,m)\|,o)=m\frac{n\omega_n}{n-2\delta}.
\]
\end{theorem}
\begin{remarkstar}
A related perspective appears in weighted integral estimates for stable minimal hypersurfaces \cite{zeng:ch06}. The present chapter keeps first-order varifold analysis and integer multiplicity at the center of the weighted construction; this clarifies which estimates are intrinsic to the current construction and which belong to the cited framework.
\end{remarkstar}

\begin{remark}
Multiplicity quantization follows from linearity of the weighted integrals, as proved in Proposition \ref{ch08:ac:multiplicity-quantization}.  Thus finite weighted density cannot force multiplicity one.
\end{remark}

\subsection{Organization}
The remainder of this paper is organized as follows.  In Section \ref{ch08:section:preliminaries}, we fix the rectifiable-varifold setting, the structural class, the radial weights, and the second-variation conventions.  Section \ref{ch08:section:technical-lemmas} then develops the weighted Hardy--Sobolev spaces, capacity approximation, compact embeddings, and weighted integral inequalities.  As a consequence of the layered-density and double-layer cutoff calculus in Section \ref{ch08:section:weighted-cutoff}, Section \ref{ch08:section:weighted-space-basic-properties} establishes curvature integrability, structural regularity, and multiplicity quantization.  Section \ref{ch08:section:rigidity-theorems-sharpness} proves direct rigidity in dimensions three through five, the full integer-multiplicity classification through dimension six, and the seven-dimensional Simons-cone obstruction.  Section \ref{ch08:section:applications-extensions} treats finite-index geometry, regular ends, and quantitative singular-set estimates.  Finally, Section \ref{ch08:section:scaling-blowdown} concludes with scaling, classical monotonicity, and blow-down conicity.

\section{Geometric and Analytic Preliminaries}\label{ch08:section:preliminaries}

\subsection{Rectifiable Sets and Varifolds}\label{ch08:subsection:rectifiable-sets-varifolds}
An $\HH^n$-measurable set $M\subset\chHR^{n+1}$ is countably $n$-rectifiable if, up to an $\HH^n$-null set, it is covered by countably many Lipschitz images of $\chHR^n$.  Approximate tangent planes exist $\HH^n$-almost everywhere, but the expression $u(x+tv)$ is not a valid definition of a derivative on an arbitrary rectifiable set because $x+tv$ need not belong to $M$.  We therefore use Menne's integration-by-parts and approximate-differentiation framework for first-order derivatives.

An integral $n$-varifold $V=v(M,\theta)$ consists of a countably $n$-rectifiable set and a locally integrable positive integer multiplicity.  Its weight measure is
\begin{equation}\label{ch08:eq:pre-weight}
 \|V\|(A)=\int_{M\cap A}\theta\,d\HH^n.
\end{equation}
Stationarity means
\begin{equation}\label{ch08:eq:pre-stationary}
 \delta V(X)=\int\operatorname{div}_SX(x)\,dV(x,S)=0
 \qquad(X\in C_c^1(\chHR^{n+1};\chHR^{n+1})).
\end{equation}
The standard first-variation and monotonicity background is given in \cite{ch08:SimonGMT2014}.
On a smooth regular component, stability is the nonnegativity of the second-variation form
\begin{equation}\label{ch08:eq:pre-second-variation}
 Q(\varphi,\varphi)=\int(|\nabla\varphi|^2-|A|^2\varphi^2)\,d\|V\|\ge0.
\end{equation}
Two-sidedness means orientability with a continuous unit normal on the regular hypersurface.

\subsection{The Structural Class of Stable Varifolds}
The \aStructural\ excludes a neighborhood in which a singular point is a union of embedded $C^{1,\alpha}$ hypersurfaces-with-boundary meeting along their common boundary with constant positive integer multiplicities.  For stable codimension-one integral varifolds, this is equivalent to the $\mathcal H^{n-1}$-null singular-set criterion in Wickramasekera's theorem.

\begin{example}\label{ch08:ex:Y-cone}
A Y-type union of three half-hyperplanes meeting at $120^\circ$ along a common axis is stationary because the three conormals sum to zero.  Its regular sheets are flat and stable, yet its singular spine has dimension $n-1$.  It violates the \aStructural\ and shows why regular-sheet stability alone cannot give the desired regularity.
\end{example}

\begin{example}\label{ch08:ex:double-plane}
For an affine hyperplane $P$, the varifold $v(P,2)$ is stationary and stable and has Euclidean volume growth.  It satisfies structural regularity but has multiplicity two.  Finite weighted density therefore cannot imply multiplicity one; the correct conclusion is the full classification with integer multiplicity.
\end{example}

\subsection{Weights, Distance, and Simons Identity}
Throughout, $d(x)=|x-o|$ and
\begin{equation}\label{ch08:eq:pre-weight-function}
 w_\delta(x)=(1+d(x)^2)^{-\delta},\qquad \delta>0.
\end{equation}
For a smooth minimal hypersurface with $n\ge2$, Simons' second-order equation specializes to the identity below \cite[Theorem~4.2.1]{ch08:Simons1968}, and the refined Kato inequality is the standard curvature input \cite{ch08:SchoenSimonYau1975}.  The identity reads
\begin{equation}\label{ch08:eq:pre-Simons}
 \frac12\Delta|A|^2=|\nabla A|^2-|A|^4.
\end{equation}
Together with the refined Kato inequality $|\nabla A|^2\ge(1+2/n)|\nabla|A||^2$, it gives
\begin{equation}\label{ch08:eq:pre-Simons-Kato}
 |A|\Delta|A|+|A|^4\ge\frac2n|\nabla|A||^2
\end{equation}
where $|A|>0$.

\subsection{Second Variation and Stability}
The following elementary calculation fixes the sign and test-function conventions used throughout the paper.  It is carried out on the smooth regular part; no smooth second-variation calculus is attributed to an arbitrary singular varifold.

\begin{proposition}\label{ch08:prop:second-variation}
Let $M\subset\chHR^{n+1}$ be a smooth hypersurface with unit normal $\nu$, and let $F_t(x)=x+t\varphi(x)\nu(x)$ for $\varphi\in C_c^\infty(M)$.  The first variation of area is $-\int_MH\varphi\,d\mu$.  If $M$ is minimal, then
\[
 \left.\frac{d^2}{dt^2}\operatorname{Area}(F_t(M))\right|_{t=0}
 =\int_M(|\nabla\varphi|^2-|A|^2\varphi^2)\,d\mu.
\]
Consequently, stability is equivalent to nonnegativity of this quadratic form for every smooth compactly supported normal variation.  The same inequality holds for compactly supported Lipschitz normal variations by local approximation.
\end{proposition}

\begin{proof}
Let $M\subset\chHR^{n+1}$ be a smooth minimal hypersurface with unit normal $\nu$, and let $\varphi\in C_c^\infty(M)$.  Consider
\begin{equation}\label{ch08:eq:normal-variation}
 F_t(x)=F_0(x)+t\varphi(x)\nu(x),
\end{equation}
where $F_0$ is the inclusion.  Choose a local orthonormal tangent frame $e_1,\ldots,e_n$ and let $A$ be the shape operator defined by $D_e\nu=-Ae$.  Then
\begin{equation}\label{ch08:eq:normal-variation-differential}
 D F_t(e_i)=(I-t\varphi A)e_i+t\varphi_i\nu,
 \qquad \varphi_i=e_i(\varphi).
\end{equation}
Since $\nu$ is orthogonal to every tangent vector,
\begin{equation}\label{ch08:eq:variation-metric}
 g_{t,ij}
 =g_{ij}-2t\varphi A_{ij}
 +t^2\left(\varphi^2(A^2)_{ij}+\varphi_i\varphi_j\right).
\end{equation}
All computations below are on the fixed compact support of $\varphi$, so the remainder terms are uniform in $t$.

Write
\begin{equation}\label{ch08:eq:metric-BC}
 B=-2\varphi A,
 \qquad C=\varphi^2A^2+d\varphi\otimes d\varphi,
\end{equation}
so that $g_t=I+tB+t^2C$ in the chosen frame.  With $H=\operatorname{tr}A$ and $|A|^2=\operatorname{tr}(A^2)$,
\begin{align}
 \operatorname{tr}B&=-2\varphi H,\label{ch08:eq:trace-B}\\
 \operatorname{tr}C&=\varphi^2|A|^2+|\nabla\varphi|^2,\label{ch08:eq:trace-C}\\
 \operatorname{tr}(B^2)&=4\varphi^2|A|^2.\label{ch08:eq:trace-B2}
\end{align}

For a matrix $I+tB+t^2C$, the determinant expansion is
\begin{align}
 \det(I+tB+t^2C)
 ={}&1+t\operatorname{tr}B\notag\\
 &+t^2\left[\operatorname{tr}C+\frac12((\operatorname{tr}B)^2-\operatorname{tr}(B^2))\right]+O(t^3).
 \label{ch08:eq:determinant-expansion}
\end{align}
Substituting \eqref{ch08:eq:trace-B}--\eqref{ch08:eq:trace-B2} gives
\begin{align}
 \det g_t
 ={}&1-2t\varphi H\notag\\
 &+t^2\left(|\nabla\varphi|^2-\varphi^2|A|^2+2\varphi^2H^2\right)+O(t^3).
 \label{ch08:eq:metric-determinant-expanded}
\end{align}
Using $\sqrt{1+z}=1+z/2-z^2/8+O(z^3)$, the area density satisfies
\begin{align}
 J_t:=\sqrt{\det g_t}
 ={}&1-t\varphi H\notag\\
 &+\frac{t^2}{2}\left(|\nabla\varphi|^2-\varphi^2|A|^2+\varphi^2H^2\right)+O(t^3).
 \label{ch08:eq:area-density-second-order}
\end{align}
The first-order term gives the usual first variation
\begin{equation}\label{ch08:eq:first-variation-normal-derived}
 \left.\frac{d}{dt}\operatorname{Area}(F_t(M))\right|_{t=0}
 =-\int_MH\varphi\chHdd\mu.
\end{equation}
Thus minimality is $H=0$ for all compactly supported normal variations.

At a minimal hypersurface, the second-order term reduces to
\begin{equation}\label{ch08:eq:second-variation-derived}
 \left.\frac{d^2}{dt^2}\operatorname{Area}(F_t(M))\right|_{t=0}
 =\int_M(|\nabla\varphi|^2-|A|^2\varphi^2)\chHdd\mu.
\end{equation}
This is exactly the quadratic form $Q(\varphi,\varphi)$ in \eqref{ch08:eq:pre-second-variation}.  Stability means that this second derivative is nonnegative for every $\varphi\in C_c^\infty(M)$.

It remains to justify the Lipschitz extension.  Let $\varphi$ be compactly supported Lipschitz on $M$, and choose a bounded smooth domain $\Omega\Subset M$ containing a neighborhood of its support.  Mollification in finitely many coordinate charts gives $\varphi_j\in C_c^\infty(\Omega)$ converging to $\varphi$ in $H^1(\Omega)$ and uniformly.  Since $|A|$ is bounded on $\overline\Omega$, both sides of the smooth stability inequality converge to their Lipschitz counterparts.  This proves the asserted extension.
\end{proof}

\begin{remark}
On a hyperplane, $A=0$ and $H=0$, so the quadratic form is $\int|\nabla\varphi|^2\,dx\ge0$.  A constant integer multiplicity multiplies both sides by the same positive factor.  This is consistent with Example \ref{ch08:ex:double-plane}.  For an immersed minimal hypersurface, the computation is local on the domain manifold.  Across a singular set, admissible test functions require the separate stable-varifold and capacity hypotheses formulated later.
\end{remark}

\section{Weighted Hardy--Sobolev Spaces and Integral Inequalities}\label{ch08:section:technical-lemmas}

\subsection{Spaces, Completeness, and Capacity Approximation}

\begin{definition}\label{ch08:ac:analytic-admissible}
Let $\mathcal A_n$ be the class of $n$-dimensional rectifiable varifolds $V$ in an open subset $U\subset\chHR^{n+1}$ such that:
\begin{enumerate}
 \item the first variation $\delta V$ is representable by integration;
 \item $\Theta^n(\|V\|,x)\ge1$ for $\|V\|$-almost every $x$;
 \item if $n>1$, $\|\delta V\|\ll\|V\|$ and the generalized mean curvature $h(V,\cdot)$ belongs to $L^n_{\mathrm{loc}}(\|V\|)$.
\end{enumerate}
\end{definition}
\begin{remark}
These are Menne's density and dimensionally critical mean-curvature hypotheses \cite{ch09:MenneSobolev2016}.  A stationary integral varifold with multiplicity at least one belongs to this class whenever its support and first variation satisfy the stated local finiteness assumptions.
\end{remark}

\begin{remark}\label{ch08:ac:Menne-framework}
For varifolds in $\mathcal A_n$, the spaces $H_q(V,Y)$ and their local versions provide a first-order Sobolev theory on rectifiable varifolds.  In particular:
\begin{enumerate}
 \item smooth approximation is available in the finite-exponent Sobolev spaces through Menne's Theorem A and Corollary A;
 \item Rellich-type compact embeddings are available under the finite-mass and zero-boundary hypotheses, together with the smallness condition on Menne's boundary-defect measure $\psi(U)$ stated in his Corollary B, where $1\le q<n$ and $1\le\alpha<nq/(n-q)$.
\end{enumerate}
\end{remark}
\begin{remark}
The approximation assertions are Menne's Theorem A and Corollary A, and the local compactness assertion is his Corollary B \cite{ch09:MenneSobolev2016}.  The global weight-gap theorem below combines this local input with an exterior estimate.
\end{remark}

\begin{definition}\label{ch08:ac:weighted-varifold-space}
For $V\in\mathcal A_n$ and $\delta>0$, define $\mathcal H_\delta(V)$ as the completion of restrictions to $\spt\|V\|$ of compactly supported Lipschitz functions $f:U\to\chHR$.  Menne's approximate-differentiation theory supplies $VDf$ for this defining class.  A scalar Lipschitz function initially given only on $\spt\|V\|$ is included through a McShane extension to $U$, so this convention does not change the space.  The norm is
\begin{equation}\label{ch08:ac:weighted-varifold-norm}
 \|u\|_{\mathcal H_\delta(V)}^2
 =\int(u^2+|VDu|^2)w_\delta\,d\|V\|.
\end{equation}
\end{definition}
\begin{remark}
On a smooth properly embedded hypersurface, this space agrees with the usual weighted space $H_\delta(M)$.  Approximation by $C_c^\infty(\reg V)$ requires Sobolev capacity and cutoff-energy control near the singular set; ambient smooth approximation within the defining Lipschitz class is proved separately below.
\end{remark}

\begin{proposition}\label{ch08:ac:weighted-completeness}
For $V\in\mathcal A_n$, the space $\mathcal H_\delta(V)$ is complete as the completion of its defining Lipschitz class, and its Cauchy limits have concrete first-order varifold representatives.  Moreover, every defining compactly supported Lipschitz function is approximated in the norm \eqref{ch08:ac:weighted-varifold-norm} by restrictions of ambient $C_c^\infty$ functions.  \end{proposition}

\begin{proof}
We first identify Cauchy sequences with genuine varifold Sobolev functions.  Let $\{u_j\}$ be a sequence of compactly supported Lipschitz functions that is Cauchy in $\mathcal H_\delta(V)$.  Since $0<w_\delta\le1$, the definitions give
\begin{equation}\label{ch08:ac:complete-L2-Cauchy}
 \|u_i-u_j\|_{L^2(w_\delta\,d\|V\|)}^2
 +\||VD(u_i-u_j)|\|_{L^2(w_\delta\,d\|V\|)}^2
 \longrightarrow0.
\end{equation}
Thus $u_j$ converges to some $u$ in the complete Hilbert space $L^2(w_\delta\,d\|V\|)$.  To identify its derivative, fix a bounded open $\Omega$ and a Lipschitz cutoff $\chi$ equal to one on $\Omega$.  On $\spt\chi$, $w_\delta$ is bounded below by a positive constant.  The product rule gives
\begin{align}
 &\int |VD(\chi(u_i-u_j))|^2\,d\|V\|\notag\\
 &\qquad\le C_\chi\int\left(|VD(u_i-u_j)|^2+|u_i-u_j|^2\right)
 \mathbf 1_{\spt\chi}\,d\|V\|\notag\\
 &\qquad\le C_{\chi,\delta,\Omega}\int\left(|VD(u_i-u_j)|^2+|u_i-u_j|^2\right)
 w_\delta\,d\|V\|.
 \label{ch08:ac:complete-local-H1}
\end{align}
Hence $\chi u_j$ is Cauchy in the local Menne $H_2$ space.  Its limit is $\chi u$, and uniqueness of the Menne derivative identifies the local limit of $VDu_j$ with $VDu$.  Independently, \eqref{ch08:ac:complete-L2-Cauchy} makes $VDu_j$ Cauchy in the complete space $L^2(w_\delta\,d\|V\|)$; denote its global limit by $g$.  Strong global convergence implies strong local convergence on every bounded localization, so $g=VDu$ almost everywhere on each bounded set and hence globally.  Therefore
\begin{equation}\label{ch08:ac:complete-global-limit}
 \int(|u_j-u|^2+|VDu_j-VDu|^2)w_\delta\,d\|V\|\longrightarrow0.
\end{equation}
This identifies every abstract Cauchy limit with a concrete first-order varifold representative and proves convergence in the defining norm.

For approximation within the defining class, take a compactly supported Lipschitz $f$ and a compact $K$ containing its support in its interior.  Menne's Theorem A \cite{ch09:MenneSobolev2016} supplies ambient smooth $f_j$, supported in $K$, such that
\begin{align}
 f_j&\longrightarrow f\quad\text{uniformly on }\spt\|V\|,\label{ch08:ac:Menne-uniform}\\
 VD(f_j-f)&\longrightarrow0\quad\text{in }\|V\|\text{-measure},\label{ch08:ac:Menne-measure}\\
 \limsup_j\operatorname{Lip}f_j&\le\Gamma\operatorname{Lip}f.
 \label{ch08:ac:Menne-Lip}
\end{align}
Because $\|V\|(K)$ is finite, \eqref{ch08:ac:Menne-uniform} and dominated convergence give
\begin{equation}\label{ch08:ac:Menne-L2-convergence}
 \int_K|f_j-f|^2w_\delta\,d\|V\|\longrightarrow0.
\end{equation}
The tangent projections of $Df_j$ and the approximate derivative of $f$ are uniformly bounded by \eqref{ch08:ac:Menne-Lip}.  Combining this bound with \eqref{ch08:ac:Menne-measure} and dominated convergence yields
\begin{equation}\label{ch08:ac:Menne-gradient-convergence}
 \int_K|VD(f_j-f)|^2w_\delta\,d\|V\|\longrightarrow0.
\end{equation}
All supports remain in $K$, so these two limits prove density in $\mathcal H_\delta(V)$.
\end{proof}
\begin{remark}
The ambient approximants may be nonzero on the singular set.  Vanishing near that set is an additional property governed by capacity.
\end{remark}

\begin{proposition}\label{ch08:ac:singular-capacity-approximation}
Let $V\in\mathcal A_n$ and let $u$ be a compactly supported Lipschitz function in the defining class of $\mathcal H_\delta(V)$.  Suppose there are $\zeta_j\in C_c^\infty(U)$ such that $0\le\zeta_j\le1$, each $\zeta_j$ vanishes in a neighborhood of $\sing V\cap\spt u$, $\zeta_j\to1$ $\|V\|$-almost everywhere on $\spt u$, and
\begin{equation}\label{ch08:ac:capacity-cutoff-energy-hypothesis}
 \int u^2|VD\zeta_j|^2w_\delta\,d\|V\|\longrightarrow0.
\end{equation}
Then $u$ belongs to the closure of $C_c^\infty(\reg V)$ in $\mathcal H_\delta(V)$.
\end{proposition}
\begin{proof}
Set $u_j=\zeta_j u$.  Since $\zeta_j$ vanishes in a neighborhood of $\sing V\cap\spt u$, each $u_j$ is Lipschitz and compactly supported in $\reg V$.  The product rule gives
\begin{equation}\label{ch08:ac:capacity-product-error}
 VD(u-u_j)=VD((1-\zeta_j)u)=(1-\zeta_j)VDu-uVD\zeta_j.
\end{equation}
Because $u$ is Lipschitz and compactly supported, $u$ and $|VDu|$ are bounded on its support, and the support has finite $\|V\|$-measure.  Since $\zeta_j\to1$ almost everywhere there, dominated convergence yields
\begin{equation}\label{ch08:ac:capacity-dominated-errors}
 \int(1-\zeta_j)^2u^2w_\delta\,d\|V\|\to0,
 \qquad
 \int(1-\zeta_j)^2|VDu|^2w_\delta\,d\|V\|\to0.
\end{equation}
Combining these limits with \eqref{ch08:ac:capacity-cutoff-energy-hypothesis} and \eqref{ch08:ac:capacity-product-error} proves $\|u-u_j\|_{\mathcal H_\delta(V)}\to0$.

For each fixed $j$, choose a bounded smooth domain $\Omega_j\Subset\reg V$ containing $\spt u_j$.  Mollification in finitely many coordinate charts gives $\varphi_{j,k}\in C_c^\infty(\Omega_j)$ converging to $u_j$ in $H^1(\Omega_j)$ and uniformly.  On the bounded domain, $w_\delta$ is bounded above and below by positive constants, so this convergence also holds in $\mathcal H_\delta(V)$.  A diagonal choice of $\varphi_{j,k}$ therefore approximates $u$ by functions in $C_c^\infty(\reg V)$.
\end{proof}
\begin{remark}
Condition \eqref{ch08:ac:capacity-cutoff-energy-hypothesis} is the cutoff-energy formulation of the Sobolev-capacity hypothesis relative to $u$.  It supplies the quantitative control that Hausdorff-measure smallness alone does not provide.
\end{remark}

\begin{proposition}\label{ch08:prop:capacity-examples}
For every ambient dimension $n\ge2$, a point has zero Dirichlet two-capacity.  In contrast, a nondegenerate smooth codimension-one segment has positive Dirichlet two-capacity although its $\HH^n$-measure is zero.  Thus Hausdorff-measure smallness alone does not justify approximation by functions compactly supported away from a singular set.
\end{proposition}

\begin{proof}
We first recall the relevant capacity and then construct the two explicit examples.
For a bounded open $\Omega\subset\chHR^n$ and a compact $K\subset\Omega$, define the Dirichlet capacity by
\begin{equation}\label{ch08:eq:dirichlet-capacity}
 \operatorname{cap}_{2,\Omega}(K)
 =\inf\left\{\int_\Omega|\nabla\eta|^2\chHdd x:
 \eta\in C_c^\infty(\Omega),\ \eta\ge1\text{ near }K\right\}.
\end{equation}
If $\operatorname{cap}_{2,\Omega}(K)=0$, there are cutoffs equal to one near $K$ with arbitrarily small Dirichlet energy.  This is a different property from $\HH^n(K)=0$.

For $n\ge3$, let $K=\{0\}$ and choose a radial $\eta_\varepsilon$ equal to one on $B_\varepsilon$, zero outside $B_{2\varepsilon}$, and linear in $r$ on the annulus.  Then $|\nabla\eta_\varepsilon|\le C/\varepsilon$, so
\begin{equation}\label{ch08:eq:point-capacity-n3}
 \int|\nabla\eta_\varepsilon|^2\chHdd x
 \le C\varepsilon^{-2}|B_{2\varepsilon}|
 \le C'\varepsilon^{n-2}\longrightarrow0.
\end{equation}
For $n=2$, a logarithmic construction is needed.  Define
\begin{equation}\label{ch08:eq:log-point-cutoff}
 \eta_\varepsilon(r)=
 \begin{cases}
 1,&0\le r\le\varepsilon^2,\\
 \dfrac{\log(\varepsilon/r)}{\log(1/\varepsilon)},&\varepsilon^2<r<\varepsilon,\\
 0,&r\ge\varepsilon.
 \end{cases}
\end{equation}
On the middle annulus, $|\eta_\varepsilon'|=(r\log(1/\varepsilon))^{-1}$.  Hence
\begin{align}
 \int|\nabla\eta_\varepsilon|^2\chHdd x
 &=\frac{2\pi}{\log^2(1/\varepsilon)}
 \int_{\varepsilon^2}^{\varepsilon}r^{-1}\chHdd r\notag\\
 &=\frac{2\pi}{\log(1/\varepsilon)}\longrightarrow0.
 \label{ch08:eq:point-capacity-n2}
\end{align}
The radial Lipschitz cutoffs can be smoothed with arbitrarily small changes in Dirichlet energy.  Thus a point has zero two-capacity for every $n\ge2$, despite the different radial constructions.

Let $Q\subset\chHR^{n-1}$ be a nondegenerate closed cube, let $U\subset\chHR^{n-1}$ be an open bounded cube containing $Q$, and consider
\begin{equation}\label{ch08:eq:codim-one-segment}
 K=\{0\}\times Q\subset\Omega=(-1,1)\times U.
\end{equation}
Then $\HH^n(K)=0$.  Nevertheless, let $\eta\in C_c^\infty(\Omega)$ satisfy $\eta\ge1$ near $K$.  For each fixed $y$ in the interior of $Q$, compact support in the normal direction gives a point $t_y\in(0,1)$ at which $\eta(t_y,y)=0$.  Since $\eta(0,y)\ge1$,
\begin{align}
 1&\le|\eta(t_y,y)-\eta(0,y)|\notag\\
 &\le\int_0^{t_y}|\partial_t\eta(t,y)|\chHdd t\notag\\
 &\le\sqrt2\left(\int_{-1}^1|\partial_t\eta(t,y)|^2\chHdd t\right)^{1/2}.
 \label{ch08:eq:normal-line-capacity}
\end{align}
Squaring and integrating over $y$ in the interior of $Q$ (the boundary has $\HH^{n-1}$-measure zero) gives
\begin{equation}\label{ch08:eq:positive-capacity-codim-one}
 \int_\Omega|\nabla\eta|^2\chHdd x
 \ge\int_Q\int_{-1}^1|\partial_t\eta|^2\chHdd t\chHdd y
 \ge\frac12\HH^{n-1}(Q).
\end{equation}
The right-hand side is a fixed positive number independent of $\eta$.  Therefore $K$ has positive Dirichlet capacity although its $n$-dimensional Hausdorff measure is zero.
\end{proof}

\begin{remark}
For approximation away from a singular set, one must construct admissible cutoffs and control
\begin{equation}\label{ch08:eq:capacity-cutoff-error}
 \int u^2|\nabla\zeta_\varepsilon|^2\,d\mu
\end{equation}
for the particular function $u$.  If $u=|A|$, local curvature integrability is also required.  Proposition \ref{ch08:ac:singular-capacity-approximation} formulates precisely this additional energy condition.  In the rigidity argument, structural regularity supplies a smooth hypersurface before curvature test functions are introduced.
\end{remark}

\subsection{Compact Embedding and Weight-Gap Sharpness}

\begin{proposition}\label{ch08:ac:varifold-compact}
Let $V\in\mathcal A_n$ have proper support in $\chHR^{n+1}$ and suppose that bounded sets in its support satisfy the local Rellich property for the Menne derivative.  Then, for every $0<\delta_0<\delta_1$, the weighted embedding
\begin{equation}\label{ch08:ac:varifold-compact-map}
 \mathcal H_{\delta_0}(V)\hookrightarrow L^2_{\delta_1}(\|V\|)
\end{equation}
is compact.  For a bounded $\Omega$ such that $E_\Omega:=\operatorname{spt}\|V\|\setminus\Omega$ is nonempty, define
\begin{equation}\label{ch08:ac:varifold-R-Omega}
 R_\Omega=\inf_{x\in E_\Omega}d(x).
\end{equation}
The exterior estimate is
\begin{equation}\label{ch08:ac:varifold-tail}
 \int_{\operatorname{spt}\|V\|\setminus\Omega}u^2w_{\delta_1}\,d\|V\|
 \le(1+R_\Omega^2)^{-(\delta_1-\delta_0)}
 \int_{\operatorname{spt}\|V\|\setminus\Omega}u^2w_{\delta_0}\,d\|V\|.
\end{equation}
If $E_\Omega$ is empty, both integrals vanish.  For $\Omega=B_R(o)$, one has $R_\Omega\ge R$.
\end{proposition}

\begin{proof}
Let $\{u_j\}$ be bounded in $\mathcal H_{\delta_0}(V)$, say
\begin{equation}\label{ch08:ac:compact-bounded-source}
 \sup_j\int(u_j^2+|VDu_j|^2)w_{\delta_0}\,d\|V\|\le B^2.
\end{equation}
Because $\spt\|V\|$ is proper, $\spt\|V\|\cap\overline B_k(o)$ is compact for every $k$.  Choose Lipschitz functions $\chi_k$ with
\begin{equation}\label{ch08:ac:compact-cutoffs}
 \mathbf 1_{B_k(o)}\le\chi_k\le\mathbf 1_{B_{k+1}(o)},
 \qquad |D\chi_k|\le C_k.
\end{equation}
The varifold product rule for a Lipschitz multiplier gives
\begin{equation}\label{ch08:ac:compact-product-rule}
 VD(\chi_k u_j)=\chi_k VDu_j+u_j VD\chi_k.
\end{equation}
On the bounded set $B_{k+1}(o)$, the weights $w_{\delta_0}$ and $w_{\delta_1}$ are bounded above and below by positive constants depending on $k,\delta_0,\delta_1$.  Consequently, \eqref{ch08:ac:compact-bounded-source} and \eqref{ch08:ac:compact-product-rule} give a local unweighted $H_2$ bound for $\chi_k u_j$.  The assumed local Rellich property yields a subsequence converging strongly in $L^2(B_k(o))$.

We next quantify the part omitted by every bounded exhaustion set.  If $R>0$ and $x\notin B_R(o)$, then
\begin{equation}\label{ch08:ac:compact-ratio-calculation}
 \frac{w_{\delta_1}(x)}{w_{\delta_0}(x)}
 =(1+d(x)^2)^{-(\delta_1-\delta_0)}
 \le(1+R^2)^{-(\delta_1-\delta_0)}.
\end{equation}
Multiplication by $u_j^2w_{\delta_0}$ and integration prove
\begin{align}
 \int_{\spt\|V\|\setminus B_R(o)}u_j^2w_{\delta_1}\,d\|V\|
 &\le(1+R^2)^{-(\delta_1-\delta_0)}
 \int_{\spt\|V\|\setminus B_R(o)}u_j^2w_{\delta_0}\,d\|V\|\notag\\
 &\le B^2(1+R^2)^{-(\delta_1-\delta_0)}.
 \label{ch08:ac:compact-uniform-tail}
\end{align}
For a general bounded $\Omega$ as in the statement, every $x\in E_\Omega$ satisfies $d(x)\ge R_\Omega$.  Applying the ratio calculation \eqref{ch08:ac:compact-ratio-calculation} with $R_\Omega$ in place of $R$ proves \eqref{ch08:ac:varifold-tail}.  The compactness argument below uses $\Omega=B_R(o)$, for which $R_\Omega\ge R$ and $R\to\infty$.

For each $k$, successive extraction and the local Rellich property give a diagonal subsequence, still denoted by $u_j$, that is Cauchy in every $L^2_{\delta_1}(B_k(o))$.  Given $\varepsilon>0$, choose $k$ so that each exterior squared norm in \eqref{ch08:ac:compact-uniform-tail} with $R=k$ is less than $\varepsilon^2/16$.  The interior squared differences of this diagonal subsequence have limsup less than $\varepsilon^2/4$.  Since $\|a-b\|^2\le2\|a\|^2+2\|b\|^2$, each exterior squared difference is at most $\varepsilon^2/4$.  Splitting at $B_k(o)$ gives
\begin{equation}\label{ch08:ac:compact-cauchy-split}
 \limsup_{i,j\to\infty}\|u_i-u_j\|_{L^2_{\delta_1}}^2
 \le\frac{\varepsilon^2}{4}+\frac{\varepsilon^2}{4}
 <\varepsilon^2.
\end{equation}
Because the same diagonal subsequence satisfies this estimate for every $\varepsilon>0$, it is Cauchy in the complete space $L^2_{\delta_1}(\|V\|)$.  Continuity follows from $w_{\delta_1}\le w_{\delta_0}$, and compactness follows from the convergent subsequence just constructed.
\end{proof}

\begin{proposition}\label{ch08:ac:gap-sharpness}
On $M=\chHR^n$ with $o=0$ and $\delta_0>0$, compactness of
\[
 H_{\delta_0}(\chHR^n)\hookrightarrow L^2_{\delta_1}(\chHR^n)
\]
holds precisely when $\delta_1>\delta_0$.  If $\delta_1=\delta_0$, it is continuous but not compact; if $0<\delta_1<\delta_0$, it is not continuous.
\end{proposition}
\begin{proof}
The positive-gap case follows from Proposition \ref{ch08:ac:varifold-compact}.  For the other cases, choose a nonzero $\eta\in C_c^\infty(B_1)$ and $x_j$ with $|x_j|=R_j\to\infty$, and set
\begin{equation}\label{ch08:ac:gap-translation}
 u_j(x)=R_j^{\delta_0}\eta(x-x_j).
\end{equation}
On the support of $u_j$, $w_{\delta_0}$ is comparable to $R_j^{-2\delta_0}$.  Hence the source norms are uniformly bounded, while
\begin{equation}\label{ch08:ac:gap-source-lower}
 \liminf_j\|u_j\|_{\delta_0}>0.
\end{equation}
For compactly supported test functions, the supports are eventually disjoint; density of such functions in $H_{\delta_0}$ then gives $u_j\rightharpoonup0$.  If $\delta_1=\delta_0$, compactness would force a subsequence to converge strongly to zero, contradicting \eqref{ch08:ac:gap-source-lower}.
If $0<\delta_1<\delta_0$, then
\begin{equation}\label{ch08:ac:gap-target-blowup}
 \|u_j\|_{\delta_1}^2
 \asymp R_j^{2(\delta_0-\delta_1)}\longrightarrow\infty,
\end{equation}
which rules out continuity.
\end{proof}

\begin{example}\label{ch08:ex:weight-gap-parameters}
Take $\delta_0=1/2$ and $\delta_1=1$.  The general tail estimate \eqref{ch08:ac:varifold-tail} has exponent $-1/2$:
\begin{equation}\label{ch08:eq:gap-example-tail}
 \int_{d>R}u^2w_1\chHdd\mu
 \le(1+R^2)^{-1/2}\int u^2w_{1/2}\chHdd\mu.
\end{equation}
Proposition \ref{ch08:ac:varifold-compact} therefore gives compactness.  For $\delta_1=\delta_0=1/2$, Proposition \ref{ch08:ac:gap-sharpness} gives noncompactness on flat space.  For $\delta_1=1/4$, \eqref{ch08:ac:gap-target-blowup} shows that even continuity fails.  These three cases verify the full sharpness statement in Proposition \ref{ch08:ac:gap-sharpness}.
\end{example}

\subsection{Hardy Regimes and Gradient-Only Counterexamples}

\begin{theorem}\label{ch08:ac:weighted-Hardy}
Let $M^n$ be a complete noncompact smooth minimal hypersurface in $\chHR^{n+1}$ with $n\ge3$, and suppose
\begin{equation}\label{ch08:ac:Hardy-subcritical}
 0<\delta<\frac n2-1.
\end{equation}
Then there exists $C=C(n,\delta)$ such that, for every $u\in C_c^1(M)$,
\begin{equation}\label{ch08:ac:weighted-Hardy-inequality}
 \int_Mu^2\frac{w_\delta}{1+d^2}\,d\mu
 \le C\int_M|\nabla u|^2w_\delta\,d\mu.
\end{equation}
\end{theorem}

\begin{proof}
Carron's sharp Hardy inequality for complete noncompact minimal submanifolds states
\begin{equation}\label{ch08:ac:Carron}
 \frac{(n-2)^2}{4}\int_Mv^2d^{-2}\,d\mu
 \le\int_M|\nabla v|^2\,d\mu;
\end{equation}
see \cite[Theorem~A]{ch08:BatistaMirandolaVitorio2017} and the improved hypersurface discussion in \cite{ch06:CabreMiraglio2022}.  Apply it to $v=q_\delta u$, where $q_\delta=w_\delta^{1/2}$.  Setting
\begin{align}
 L&=\int u^2w_\delta d^{-2}\,d\mu,\label{ch08:ac:Hardy-L}\\
 G&=\int|\nabla u|^2w_\delta\,d\mu,\label{ch08:ac:Hardy-G}\\
 H&=\int u^2|\nabla q_\delta|^2\,d\mu,\label{ch08:ac:Hardy-H}
\end{align}
we obtain, for every $\varepsilon>0$,
\begin{equation}\label{ch08:ac:Hardy-expanded}
 \frac{(n-2)^2}{4}L
 \le(1+\varepsilon)G+(1+\varepsilon^{-1})H.
\end{equation}
Since
\begin{equation}\label{ch08:ac:Hardy-q-bound}
 |\nabla q_\delta|^2
 =\delta^2\frac{d^2}{(1+d^2)^2}w_\delta|\nabla_Md|^2
 \le\delta^2w_\delta d^{-2},
\end{equation}
we have $H\le\delta^2L$.  Therefore
\begin{equation}\label{ch08:ac:Hardy-absorption}
 \left(\frac{(n-2)^2}{4}-(1+\varepsilon^{-1})\delta^2\right)L
 \le(1+\varepsilon)G.
\end{equation}
Condition \eqref{ch08:ac:Hardy-subcritical} is equivalent to $\delta^2<(n-2)^2/4$.  Choosing $\varepsilon$ sufficiently large makes the coefficient positive.  Finally,
\begin{equation}\label{ch08:ac:Hardy-J-le-L}
 \int u^2\frac{w_\delta}{1+d^2}\,d\mu
 \le\int u^2w_\delta d^{-2}\,d\mu=L,
\end{equation}
which completes the proof.
\end{proof}

\begin{proposition}\label{ch08:ac:Hardy-counterexample}
Let $M=\chHR^n$ and $\delta\ge n/2-1$.  There is no finite constant $C$ for which \eqref{ch08:ac:weighted-Hardy-inequality} holds for all compactly supported smooth $u$.
\end{proposition}

\begin{proof}
Choose a radial Lipschitz function $u_R$ such that
\begin{equation}\label{ch08:ac:Hardy-plateau}
 u_R=1\quad\text{on }B_R,
 \qquad u_R=0\quad\text{outside }B_{2R},
 \qquad |\nabla u_R|\le C/R
\end{equation}
on $B_{2R}\setminus B_R$.  Its weighted gradient energy satisfies
\begin{equation}\label{ch08:ac:Hardy-counter-right}
 R^{-2}\int_{B_{2R}\setminus B_R}w_\delta\,dx
 \le C R^{n-2\delta-2}.
\end{equation}
If $\delta>n/2-1$, this upper bound tends to zero, whereas the left-hand side of \eqref{ch08:ac:weighted-Hardy-inequality} is bounded below by the fixed positive number
\begin{equation}\label{ch08:ac:Hardy-counter-left}
 \int_{B_1}\frac{w_\delta}{1+d^2}\,dx>0.
\end{equation}
At the endpoint $\delta=n/2-1$, the upper bound in \eqref{ch08:ac:Hardy-counter-right} is instead uniformly bounded.  On the other hand, since $u_R=1$ on $B_R$ and $\delta+1=n/2$,
\begin{align}
 \int_Mu_R^2\frac{w_\delta}{1+d^2}\,dx
 &\ge\int_{B_R}(1+|x|^2)^{-n/2}\,dx\notag\\
 &\ge c_n\log R-C_n
 \label{ch08:ac:Hardy-critical-log-divergence}
\end{align}
for some $c_n>0$ and $C_n<\infty$.  Thus the ratio of the two sides is unbounded at the endpoint as well.  Smoothing each $u_R$ without changing these asymptotic bounds gives a smooth counterexample sequence in both cases.
\end{proof}

\begin{remark}\label{ch08:ac:Hardy-regimes}
The failure in Proposition \ref{ch08:ac:Hardy-counterexample} does not contradict Proposition \ref{ch08:ac:varifold-compact}.  Compactness uses the full weighted Sobolev norm, including $\int u^2w_{\delta_0}$, whereas the Hardy inequality compares the lifted position norm with the gradient alone.  We therefore keep these two regimes separate in every subsequent curvature estimate.
\end{remark}

\begin{proposition}\label{ch08:ac:no-gradient-tail}
Let $M=\chHR^n$ and $\delta>0$.  There is no function $c(R)\to0$ such that
\begin{equation}\label{ch08:ac:no-gradient-tail-inequality}
 \int_{\chHR^n}u^2w_{\delta+1}\,dx
 \le c(R)\int_{\chHR^n}|\nabla u|^2w_\delta\,dx
\end{equation}
for every $R>1$ and every $u\in C_c^\infty(\chHR^n\setminus B_R)$.
\end{proposition}
\begin{proof}
Fix a nonzero $\eta\in C_c^\infty(\{1<|y|<2\})$ and define the annular dilations
\begin{equation}\label{ch08:ac:annular-dilation}
 u_R(x)=R^{\delta+1-n/2}\eta(x/R).
\end{equation}
Then $\spt u_R\subset\{R<|x|<2R\}$, so each $u_R$ is an admissible competitor.  Its gradient is
\begin{equation}\label{ch08:ac:annular-dilation-gradient}
 \nabla u_R(x)=R^{\delta-n/2}(\nabla\eta)(x/R).
\end{equation}
The change of variables $x=Ry$ therefore gives
\begin{align}
 \int|\nabla u_R|^2w_\delta\,dx
 &=R^{2\delta-n}\int|\nabla\eta(y)|^2
 (1+R^2|y|^2)^{-\delta}R^n\,dy\notag\\
 &=R^{2\delta}\int|\nabla\eta(y)|^2
 (1+R^2|y|^2)^{-\delta}\,dy\notag\\
 &\longrightarrow\int|\nabla\eta(y)|^2|y|^{-2\delta}\,dy>0.
 \label{ch08:ac:annular-gradient-limit}
\end{align}
The limit follows from dominated convergence because $1<|y|<2$ on $\spt\eta$.  For the left side of \eqref{ch08:ac:no-gradient-tail-inequality}, the same substitution gives
\begin{align}
 \int u_R^2w_{\delta+1}\,dx
 &=R^{2\delta+2-n}\int\eta(y)^2
 (1+R^2|y|^2)^{-\delta-1}R^n\,dy\notag\\
 &\longrightarrow\int\eta(y)^2|y|^{-2\delta-2}\,dy>0.
 \label{ch08:ac:annular-L2-limit}
\end{align}
Both limiting integrals are finite and positive.  Consequently,
\begin{equation}\label{ch08:ac:annular-ratio-limit}
 \frac{\int u_R^2w_{\delta+1}\,dx}
 {\int|\nabla u_R|^2w_\delta\,dx}
 \longrightarrow
 \frac{\int\eta^2|y|^{-2\delta-2}\,dy}
 {\int|\nabla\eta|^2|y|^{-2\delta}\,dy}>0.
\end{equation}
If \eqref{ch08:ac:no-gradient-tail-inequality} held, this ratio would be at most $c(R)$, contradicting $c(R)\to0$.
\end{proof}

\begin{remark}
Proposition \ref{ch08:ac:no-gradient-tail} does not contradict Proposition \ref{ch08:ac:varifold-compact}.  Compactness uses the full source norm, including $\int u^2w_{\delta_0}$, to obtain a uniform exterior factor.  The obstruction here concerns an improvement that uses only the gradient norm.  The two statements therefore address different inequalities and cannot be substituted for one another.
\end{remark}

\subsection{Michael--Simon and Weighted Energy Inequalities}

\begin{theorem}\label{ch08:ac:MS-background}
For a smooth $n$-dimensional hypersurface $M\subset\chHR^{n+1}$ with $n\ge2$, let $p_*=n/(n-1)$.  For every $u\in C_c^1(M)$,
\begin{equation}\label{ch08:ac:MS-L1}
 \left(\int_M|u|^{p_*}\,d\mu\right)^{1/p_*}
 \le C(n)\int_M(|\nabla u|+|H u|)\,d\mu.
\end{equation}
For minimal $M$,
\begin{equation}\label{ch08:ac:MS-L2}
 \left(\int_M|u|^{2p_*}\,d\mu\right)^{1/p_*}
 \le C(n)\left(\int_Mu^2\,d\mu\right)^{1/2}
 \left(\int_M|\nabla u|^2\,d\mu\right)^{1/2}.
\end{equation}
\end{theorem}
\begin{remark}
Both unweighted estimates are external inputs; see \cite[Theorem~1.1]{ch06:CabreMiraglio2022} and \cite{ch08:MichaelSimon1973}.  In the weighted application below, the test function is $q_\delta u$, and its zero-order integral is denoted by
\begin{equation}\label{ch08:ac:weighted-Z}
 Z_\delta(u)=\int u^2w_\delta\,d\mu.
\end{equation}
\end{remark}

\begin{theorem}\label{ch08:ac:weighted-MS-corrected}
Let $M^n$ be a smooth minimal hypersurface in $\chHR^{n+1}$ with $n\ge2$, $p_*=n/(n-1)$, and $\delta>0$.  For $u\in C_c^1(M)$, define
\begin{align}
 Z_\delta(u)&=\int_Mu^2w_\delta\,d\mu,\label{ch08:ac:MS-Z}\\
 G_\delta(u)&=\int_M|\nabla u|^2w_\delta\,d\mu,\label{ch08:ac:MS-G}\\
 H_\delta(u)&=\int_Mu^2(1+d^2)^{-1}w_\delta\,d\mu.\label{ch08:ac:MS-H}
\end{align}
Then
\begin{equation}\label{ch08:ac:weighted-MS-product}
 \left(\int_M(|u|^2w_\delta)^{p_*}\,d\mu\right)^{1/p_*}
 \le C(n,\delta)Z_\delta(u)^{1/2}
 \left(G_\delta(u)+H_\delta(u)\right)^{1/2}.
\end{equation}
In particular,
\begin{equation}\label{ch08:ac:weighted-MS-sum}
 \left(\int_M(|u|^2w_\delta)^{p_*}\,d\mu\right)^{1/p_*}
 \le C(n,\delta)(Z_\delta+G_\delta+H_\delta).
\end{equation}
If $M$ is complete noncompact and $\delta<n/2-1$, Theorem \ref{ch08:ac:weighted-Hardy} further gives
\begin{equation}\label{ch08:ac:weighted-MS-subcritical}
 \left(\int_M(|u|^2w_\delta)^{p_*}\,d\mu\right)^{1/p_*}
 \le C(n,\delta)Z_\delta(u)^{1/2}G_\delta(u)^{1/2}.
\end{equation}
\end{theorem}

\begin{proof}
We apply the unweighted inequality directly to the weighted function; no annular decomposition is needed.  Put
\begin{equation}\label{ch08:ac:MS-direct-test}
 v=q_\delta u,\qquad q_\delta=w_\delta^{1/2}=(1+d^2)^{-\delta/2}.
\end{equation}
Since $u$ has compact support and $q_\delta$ is smooth, $v\in C_c^1(M)$.  The product rule and the definition of $q_\delta$ give
\begin{align}
 \nabla v&=q_\delta\nabla u+u\nabla q_\delta,\label{ch08:ac:MS-direct-product}\\
 |\nabla q_\delta|^2
 &=\delta^2\frac{d^2}{(1+d^2)^2}w_\delta|\nabla d|^2
 \le\delta^2(1+d^2)^{-1}w_\delta.\label{ch08:ac:MS-direct-weight-gradient}
\end{align}
Consequently,
\begin{align}
 |\nabla v|^2
 &\le2w_\delta|\nabla u|^2+2u^2|\nabla q_\delta|^2\notag\\
 &\le2w_\delta|\nabla u|^2+2\delta^2u^2(1+d^2)^{-1}w_\delta,
 \label{ch08:ac:MS-direct-gradient-bound}
\end{align}
and therefore
\begin{equation}\label{ch08:ac:MS-direct-GH}
 \int_M|\nabla v|^2\,d\mu\le2(1+\delta^2)(G_\delta(u)+H_\delta(u)).
\end{equation}
Also, $|v|^2=u^2w_\delta$ and $|v|^{2p_*}=(|u|^2w_\delta)^{p_*}$.  Applying \eqref{ch08:ac:MS-L2} to $v$ yields
\begin{align}
 \left(\int_M(|u|^2w_\delta)^{p_*}\,d\mu\right)^{1/p_*}
 &=\left(\int_M|v|^{2p_*}\,d\mu\right)^{1/p_*}\notag\\
 &\le C(n)Z_\delta(u)^{1/2}
 \left(\int_M|\nabla v|^2\,d\mu\right)^{1/2}\notag\\
 &\le\sqrt{2(1+\delta^2)}\,C(n)Z_\delta(u)^{1/2}
 (G_\delta(u)+H_\delta(u))^{1/2}.
 \label{ch08:ac:MS-direct-conclusion}
\end{align}
This proves \eqref{ch08:ac:weighted-MS-product}.  The inequality $ab\le(a^2+b^2)/2$ applied to the two square-root factors gives \eqref{ch08:ac:weighted-MS-sum}.  Finally, when $M$ is complete noncompact and $\delta<n/2-1$, Theorem \ref{ch08:ac:weighted-Hardy} gives
\begin{equation}\label{ch08:ac:MS-direct-Hardy}
 H_\delta(u)\le C(n,\delta)G_\delta(u).
\end{equation}
Substituting this estimate into \eqref{ch08:ac:MS-direct-conclusion} proves \eqref{ch08:ac:weighted-MS-subcritical} without discarding $Z_\delta$.
\end{proof}

\begin{remark}\label{ch08:ac:MS-correction-explanation}
The weighted target is $(|u|^2w_\delta)^{p_*}$, which is exactly $|q_\delta u|^{2p_*}$.  This identity explains why the direct test \eqref{ch08:ac:MS-direct-test} preserves the full power of the weight.  Localizing a norm with only one power of $w_\delta$ in the integrand would instead produce an annular factor $\lambda_k^{1/p_*}$ rather than $\lambda_k$, and $\lambda_k^{1/p_*}\le\lambda_k$ is false for $0<\lambda_k<1$.  More generally, for a partition $\{A_k\}$ and $p_*>1$, the quantity $\sum_k\|f\|_{L^{p_*}(A_k)}$ need not bound $\|f\|_{L^{p_*}}$: taking $f=1$ on $N$ equal disjoint sets of measure one gives $N$ on one side and $N^{1/p_*}$ on the other.  The direct weighted test avoids this obstruction and retains the full zero-order quantity $Z_\delta$.
\end{remark}

\section{Weighted Layered Density and Cutoff Calculus}\label{ch08:section:weighted-cutoff}

\subsection{Weighted Density and Euclidean Volume Growth}

\begin{definition}\label{ch08:ac:layered-density}
For a Radon measure $\mu$ on $\chHR^{n+1}$, $o\in\chHR^{n+1}$, and $0<\delta<n/2$, define
\begin{align}
 D_{\mathrm{in},\delta}(R)&=R^{-n}\int_{B_R(o)}w_\delta\,d\mu,\label{ch08:ac:Din}\\
 D_{\mathrm{out},\delta}(R)&=R^{-(n-2\delta)}\int_{B_R(o)}w_\delta\,d\mu,\label{ch08:ac:Dout}\\
 \Theta_\delta(\mu,o)&=\sup_{R>0}\max\{D_{\mathrm{in},\delta}(R),D_{\mathrm{out},\delta}(R)\}.\label{ch08:ac:Theta}
\end{align}
\end{definition}

\begin{theorem}\label{ch08:ac:density-equivalence}
For every Radon measure $\mu$ and $0<\delta<n/2$,
\begin{equation}\label{ch08:ac:density-equivalence-statement}
 \Theta_\delta(\mu,o)<\infty
 \quad\Longleftrightarrow\quad
 \mu(B_R(o))\le\Lambda R^n\quad(R>0)
\end{equation}
for some finite $\Lambda$.  If $\Theta=\Theta_\delta(\mu,o)<\infty$, then
\begin{equation}\label{ch08:ac:Theta-to-EVG}
 \mu(B_R(o))\le2^\delta\Theta R^n.
\end{equation}
Conversely, $\mu(B_R(o))\le\Lambda R^n$ implies
\begin{equation}\label{ch08:ac:EVG-to-Theta}
 \Theta_\delta(\mu,o)
 \le\left(1+\frac{2\delta}{n+2}+\frac{2\delta}{n-2\delta}\right)\Lambda.
\end{equation}
\end{theorem}

\begin{proof}
Translate $o$ to zero.  Since $w_\delta\ge(1+R^2)^{-\delta}$ on $B_R$, for $R\le1$ we use the inner density and for $R\ge1$ the outer density:
\begin{align}
 \mu(B_R)&\le(1+R^2)^\delta R^nD_{\mathrm{in},\delta}(R)
 \le2^\delta\Theta R^n\quad(R\le1),\label{ch08:ac:mass-small}\\
 \mu(B_R)&\le(1+R^2)^\delta R^{n-2\delta}D_{\mathrm{out},\delta}(R)
 \le2^\delta\Theta R^n\quad(R\ge1).\label{ch08:ac:mass-large}
\end{align}
For the converse, we derive the radial identity directly.  For $0\le t<R$,
\begin{equation}\label{ch08:eq:radial-primitive}
 (1+t^2)^{-\delta}=(1+R^2)^{-\delta}+2\delta\int_t^Rr(1+r^2)^{-\delta-1}\,dr.
\end{equation}
Substituting $t=d(x)$, integrating over $B_R$, and applying Tonelli's theorem gives
\begin{equation}\label{ch08:ac:radial-distribution}
 \int_{B_R}w_\delta\,d\mu
 =(1+R^2)^{-\delta}\mu(B_R)
 +2\delta\int_0^Rr(1+r^2)^{-\delta-1}\mu(B_r)\,dr.
\end{equation}
No absolute continuity of $r\mapsto\mu(B_r)$ is required.

Substituting $\mu(B_r)\le\Lambda r^n$, splitting the integral at $r=1$, and using
\begin{align}
 2\delta\int_0^1r^{n+1}\,dr&=\frac{2\delta}{n+2},\label{ch08:ac:density-near-zero}\\
 2\delta\int_1^Rr^{n-2\delta-1}\,dr
 &\le\frac{2\delta}{n-2\delta}R^{n-2\delta},\label{ch08:ac:density-far}
\end{align}
gives \eqref{ch08:ac:EVG-to-Theta} for $R\ge1$.  For $R<1$, both normalized integrals are bounded directly by
\begin{equation}\label{ch08:ac:density-small-R-converse}
 R^{-n}\int_{B_R}w_\delta\,d\mu\le\Lambda,
 \qquad
 R^{-(n-2\delta)}\int_{B_R}w_\delta\,d\mu
 \le\Lambda R^{2\delta}\le\Lambda.
\end{equation}
Thus the stated constant controls both densities at every scale.
\end{proof}

\subsection{Base Points, Radial First Variation, and Weight Comparison}

\begin{proposition}\label{ch08:ac:basepoint}
Let $V$ be a stationary integral $n$-varifold, let $\mu=\|V\|$, and let $0<\delta<n/2$.  If $\Theta_\delta(\mu,o)<\infty$, then $\Theta_\delta(\mu,o')<\infty$ for every $o'\in\chHR^{n+1}$.  More precisely, if $\mu(B_R(o))\le\Lambda R^n$ for all $R>0$ and $D=|o-o'|$, then
\begin{equation}\label{ch08:ac:basepoint-shifted-growth}
 \mu(B_r(o'))\le2^n\Lambda r^n\qquad(r>0).
\end{equation}
\end{proposition}
\begin{proof}
The classical monotonicity formula for a stationary varifold says that $r^{-n}\mu(B_r(o'))$ is nondecreasing, whether or not $o'$ belongs to the support.  Therefore
\begin{align}
 \frac{\mu(B_r(o'))}{r^n}
 &\le\frac{\mu(B_{r+D}(o'))}{(r+D)^n}\notag\\
 &\le\frac{\mu(B_{r+2D}(o))}{(r+D)^n}\notag\\
 &\le\Lambda\left(\frac{r+2D}{r+D}\right)^n
 \le2^n\Lambda.
 \label{ch08:ac:basepoint-monotonicity-shift}
\end{align}
The second line uses $|x-o|\le|x-o'|+D$, and the last uses $r+2D\le2(r+D)$.  This proves \eqref{ch08:ac:basepoint-shifted-growth}.  Applying Theorem \ref{ch08:ac:density-equivalence} at $o'$ gives the weighted conclusion.
\end{proof}

\begin{remark}\label{ch08:ac:basepoint-atom}
A point mass at $o'\ne o$ satisfies a centered estimate $\mu(B_R(o))\le\Lambda R^n$ for some $\Lambda$, but $\mu(B_r(o'))/r^n=r^{-n}$ blows up as $r\downarrow0$.  Thus the base-point assertion for every scale is not valid for an arbitrary Radon measure.  Large-scale growth alone is base-point independent; monotonicity is what controls the new small-scale ratios.
\end{remark}

For an explicit comparison between base points, set $d_o(x)=|x-o|$ and $d_{o'}(x)=|x-o'|$.  Since $d_{o'}\le d_o+D$,
\begin{equation}\label{ch08:ac:weight-basepoint-algebra}
 1+d_{o'}^2\le2(1+D^2)(1+d_o^2).
\end{equation}
Raising this inequality to the power $-\delta$ gives
\begin{equation}\label{ch08:ac:weight-basepoint-lower}
 (1+d_{o'}^2)^{-\delta}\ge[2(1+D^2)]^{-\delta}(1+d_o^2)^{-\delta}.
\end{equation}
Reversing the roles of $o$ and $o'$ gives the opposite comparison.  Thus the weights are comparable at fixed base points, while Proposition \ref{ch08:ac:basepoint} supplies the stronger all-scale measure-theoretic statement needed by this paper.

\begin{proposition}\label{ch08:ac:weighted-first-variation}
For a stationary integral $n$-varifold $V$, let $y=x-o$, $r=|y|$, and $X=\chi(r)w_\delta(r)y$ with an even $\chi\in C_c^\infty(\chHR)$.  Then
\begin{equation}\label{ch08:ac:weighted-divergence}
 \operatorname{div}_SX
 =n\chi w_\delta+(\chi'w_\delta+\chi w_\delta')\frac{|y^T|^2}{r},
\end{equation}
and stationarity gives
\begin{equation}\label{ch08:ac:weighted-first-variation-identity}
 0=\int\left[n\chi w_\delta+(\chi'w_\delta+\chi w_\delta')\frac{|y^T|^2}{r}\right]dV(x,S).
\end{equation}
In particular, the weight correction is nonpositive because $w_\delta'=-2\delta r(1+r^2)^{-\delta-1}\le0$.
\end{proposition}

\begin{proof}
Because $\chi$ and $w_\delta$ are smooth even functions of $r$, $X$ is a compactly supported $C^1$ ambient vector field, including at $r=0$.  Differentiating $X$ in a tangent direction $v$ gives
\begin{equation}\label{ch08:ac:directional-weighted-X}
 D_vX=(\chi'w_\delta+\chi w_\delta')\langle\nabla r,v\rangle y+\chi w_\delta v.
\end{equation}
To evaluate the tangential divergence, choose an orthonormal basis $e_1,\dots,e_n$ of $S$.  By definition,
\begin{equation}\label{ch08:ac:weighted-div-frame}
 \operatorname{div}_SX
 =\sum_{i=1}^n\langle D_{e_i}X,e_i\rangle.
\end{equation}
The second term in \eqref{ch08:ac:directional-weighted-X} contributes $n\chi w_\delta$.  For the first term, the identities $y=r\nabla r$ and $\nabla_Sr=r^{-1}y^T$ give
\begin{align}
 \sum_{i=1}^n\langle\nabla r,e_i\rangle\langle y,e_i\rangle
 &=\langle\nabla_Sr,y\rangle
 =\frac{|y^T|^2}{r},
 \label{ch08:ac:weighted-radial-frame}
\end{align}
and hence
\begin{equation}\label{ch08:ac:weighted-div-radial-part}
 \sum_{i=1}^n(\chi'w_\delta+\chi w_\delta')
 \langle\nabla r,e_i\rangle\langle y,e_i\rangle
 =(\chi'w_\delta+\chi w_\delta')\frac{|y^T|^2}{r}.
\end{equation}
Adding the two contributions proves \eqref{ch08:ac:weighted-divergence}.  Finally,
\begin{equation}\label{ch08:ac:weighted-w-prime}
 w_\delta'(r)=\frac{d}{dr}(1+r^2)^{-\delta}
 =-2\delta r(1+r^2)^{-\delta-1},
\end{equation}
so the weight correction is nonpositive.  The apparent factor $r^{-1}$ in \eqref{ch08:ac:weighted-radial-frame} is understood by continuous extension at $r=0$, where $y^T=0$; no additional singular term is produced.
\end{proof}

\subsection{Cone Densities and Parameter Regimes}

\begin{proposition}\label{ch08:ac:cone-density-exact}
Let $\mu$ be the weight measure of an $n$-dimensional homogeneous cone with $\mu(B_R)=c_CR^n$, put $c_\Sigma=nc_C$, and let $0<\delta<n/2$.  Then
\begin{align}
 D_{\mathrm{in},\delta}(R)
 &=c_\Sigma\int_0^1(1+R^2u^2)^{-\delta}u^{n-1}\,du,\label{ch08:ac:cone-Din-integral}\\
 D_{\mathrm{out},\delta}(R)
 &=c_\Sigma\int_0^1(R^{-2}+u^2)^{-\delta}u^{n-1}\,du.\label{ch08:ac:cone-Dout-integral}
\end{align}
The inner density is nonincreasing, the outer density is nondecreasing, and
\begin{equation}\label{ch08:ac:cone-global-density}
 \Theta_\delta(\mu,o)=\frac{c_\Sigma}{n-2\delta}.
\end{equation}
For a multiplicity-one plane through $o$, $c_\Sigma=n\omega_n$.
\end{proposition}

\begin{proof}
Homogeneity gives $\int_{B_R}w_\delta\,d\mu=c_\Sigma\int_0^Rw_\delta(r)r^{n-1}\,dr$.  The substitution $r=Ru$ yields both formulas.  Their monotonicity follows pointwise in the integrands.  The supremum is the larger of the inner limit $c_\Sigma/n$ at zero and the outer limit $c_\Sigma/(n-2\delta)$ at infinity.
\end{proof}

\begin{proposition}\label{ch08:ac:critical-log}
If $\mu(B_R)\le\Lambda R^n$ and $\delta=n/2$, then
\begin{equation}\label{ch08:ac:critical-log-bound}
 \int_{B_R}w_{n/2}\,d\mu
 \le\Lambda\left(1+\frac n{n+2}+n\log R\right),\qquad R\ge1.
\end{equation}
For a plane through $o$, the weighted integral is $n\omega_n(\log R+O(1))$.  Hence the critical outer density requires a logarithmic normalization and cannot be identified with the subcritical $\Theta_\delta$.
\end{proposition}

\begin{proof}
Use \eqref{ch08:ac:radial-distribution} with $\delta=n/2$.  The boundary and central terms are bounded, while the far integral is bounded by $n\Lambda\int_1^Rr^{-1}\,dr=n\Lambda\log R$.
\end{proof}

\begin{proposition}\label{ch08:ac:supercritical-density}
If $\mu(B_R)\le\Lambda R^n$ and $\delta>n/2$, then
\begin{equation}\label{ch08:ac:supercritical-global}
 \int_{\chHR^{n+1}}w_\delta\,d\mu
 \le2\delta\Lambda\left(\frac1{n+2}+\frac1{2\delta-n}\right).
\end{equation}
For a plane through $o$,
\begin{equation}\label{ch08:ac:supercritical-plane}
 \int_{\chHR^n}(1+|x|^2)^{-\delta}\,dx
 =\frac{n\omega_n}{2}B(n/2,\delta-n/2)
 =\frac{\pi^{n/2}\Gamma(\delta-n/2)}{\Gamma(\delta)}.
\end{equation}
\end{proposition}
\begin{proof}
The boundary term in the radial distribution identity tends to zero because $n-2\delta<0$.  The remaining integral is bounded by
\begin{equation}\label{ch08:ac:supercritical-proof-integral}
 2\delta\Lambda\left(\int_0^1r^{n+1}\,dr+\int_1^\infty r^{n-2\delta-1}\,dr\right),
\end{equation}
which gives \eqref{ch08:ac:supercritical-global}.  On a plane, polar coordinates and $t=r^2$ give the beta integral in \eqref{ch08:ac:supercritical-plane}.
\end{proof}

\begin{example}\label{ch08:ex:plane-density-parameters}
The plane-density formula \eqref{ch08:ac:cone-global-density} can be evaluated explicitly in any dimension.  We use
\begin{equation}\label{ch08:eq:unit-ball-even}
 \omega_{2k}=\frac{\pi^k}{k!},
\end{equation}
and
\begin{equation}\label{ch08:eq:unit-ball-odd}
 \omega_{2k+1}=\frac{2^{k+1}\pi^k}{1\cdot3\cdots(2k+1)}.
\end{equation}
Thus
\begin{equation}\label{ch08:eq:ball-values}
 \omega_3=\frac{4\pi}{3},\qquad
 \omega_4=\frac{\pi^2}{2},\qquad
 \omega_5=\frac{8\pi^2}{15},\qquad
 \omega_6=\frac{\pi^3}{6}.
\end{equation}
These values also satisfy $n\omega_n=2\pi^{n/2}/\Gamma(n/2)$, the identity used in the beta-function computation.

For $n=3$ and $\delta=6/5$, we have $n-2\delta=3/5$.  Hence
\begin{equation}\label{ch08:eq:plane-n3-example}
 \Theta_{6/5}(\HH^3\llcorner P,0)
 =\frac{3\omega_3}{3/5}=\frac{20\pi}{3}.
\end{equation}
For $n=4$ and $\delta=3/2$,
\begin{equation}\label{ch08:eq:plane-n4-example}
 \Theta_{3/2}(\HH^4\llcorner P,0)=4\omega_4=2\pi^2.
\end{equation}
For $n=5$ and $\delta=2$,
\begin{equation}\label{ch08:eq:plane-n5-example}
 \Theta_2(\HH^5\llcorner P,0)=5\omega_5=\frac{8\pi^2}{3}.
\end{equation}
For $n=6$ and $\delta=5/2$,
\begin{equation}\label{ch08:eq:plane-n6-example}
 \Theta_{5/2}(\HH^6\llcorner P,0)=6\omega_6=\pi^3.
\end{equation}
Each example satisfies $0<\delta<n/2$, and each value is strictly larger than $\omega_n$, as required by the exact cone-density formula.

These values also give explicit volume-growth constants.  For example, on the $n=6$ plane with $\delta=5/2$, the forward implication in Theorem \ref{ch08:ac:density-equivalence} yields
\begin{equation}\label{ch08:eq:n6-forward-constant}
 \HH^6(P\cap B_R)\le2^{5/2}\Theta_{5/2}(P)R^6=2^{5/2}\pi^3R^6.
\end{equation}
This is not sharp for the plane, where the left-hand side is $\omega_6R^6$; the example illustrates that the general theorem prioritizes a uniform measure-theoretic constant rather than optimality for every model.
\end{example}

\begin{example}\label{ch08:ex:critical-supercritical-parameters}
For $n=3$ at the critical index $\delta=3/2$, Proposition \ref{ch08:ac:critical-log} gives
\begin{equation}\label{ch08:eq:critical-n3-example}
 \int_{B_R}w_{3/2}\chHdd\HH^3=4\pi(\log R+O(1)).
\end{equation}
In particular, the unmodified outer density grows logarithmically, while division by $\log R$ yields the finite limit $4\pi$.

For $n=3$ and $\delta=2>n/2$, the beta formula \eqref{ch08:ac:supercritical-plane} gives
\begin{equation}\label{ch08:eq:supercritical-n3-example}
 \int_{\chHR^3}(1+|x|^2)^{-2}\chHdd x
 =\frac{\pi^{3/2}\Gamma(1/2)}{\Gamma(2)}=\pi^2.
\end{equation}
This agrees with the standard value of the integral and demonstrates that global weighted integrability, rather than logarithmic normalization, is the correct statement in the supercritical regime.
\end{example}

\subsection{Double-Layer Cutoff and Exact Energy}

\begin{definition}\label{ch08:ac:double-layer-definition}
For $R>0$, $\gamma>1$, and $R^{\gamma-1}>2$, set
\begin{equation}\label{ch08:ac:L}
 L=\log\frac{R^\gamma}{2R}>0
\end{equation}
and
\begin{equation}\label{ch08:ac:Psi}
 \Psi_{R,\gamma}(x)=
 \begin{cases}
 1,&d(x)\le R,\\
 (3R-d(x))/(2R),&R<d(x)\le2R,\\
 (2L)^{-1}\log(R^\gamma/d(x)),&2R<d(x)\le R^\gamma,\\
 0,&d(x)>R^\gamma.
 \end{cases}
\end{equation}
\end{definition}

\begin{lemma}\label{ch08:ac:cutoff-gradient}
The function $\Psi_{R,\gamma}$ is continuous and compactly supported Lipschitz.  Away from the interfaces,
\begin{equation}\label{ch08:ac:cutoff-gradient-values}
 |\nabla\Psi_{R,\gamma}|=
 \begin{cases}
 (2R)^{-1},&R<d<2R,\\
 (2dL)^{-1},&2R<d<R^\gamma,\\
 0,&\text{otherwise}.
 \end{cases}
\end{equation}
The inner and outer gradient supports are disjoint.
\end{lemma}

\begin{proof}
At $d=R$, the first two branches equal one; at $d=2R$, both transition branches equal one-half; at $d=R^\gamma$, the logarithm vanishes.  The gradient formulas follow by direct differentiation.
\end{proof}

\begin{proposition}\label{ch08:ac:cutoff-energy}
For a smooth hypersurface $M$ and a smooth function $u$, define
\begin{equation}\label{ch08:ac:C-energy}
 \mathcal C_{R,\gamma}(u)=\int_Mu^2w_\delta|\nabla_M\Psi_{R,\gamma}|^2\,d\mu.
\end{equation}
Then $\mathcal C_{R,\gamma}=\mathcal C_{\mathrm{in}}+\mathcal C_{\mathrm{out}}$, where
\begin{align}
 \mathcal C_{\mathrm{in}}
 &=\frac1{4R^2}\int_{R<d<2R}u^2w_\delta|\nabla_Md|^2\,d\mu,\label{ch08:ac:Cin-exact}\\
 \mathcal C_{\mathrm{out}}
 &=\frac1{4L^2}\int_{2R<d<R^\gamma}u^2w_\delta d^{-2}|\nabla_Md|^2\,d\mu.\label{ch08:ac:Cout-exact}
\end{align}
The weight-gradient term in a weighted stability test is separate and cannot be assigned to either annulus.
\end{proposition}

\begin{proof}
This follows immediately from Lemma \ref{ch08:ac:cutoff-gradient}.
\end{proof}

\begin{example}\label{ch08:ex:cutoff-parameters}
The condition $R^{\gamma-1}>2$ is not redundant.  If $R=4$ and $\gamma=3/2$, then
\begin{equation}\label{ch08:eq:degenerate-cutoff-example}
 R^{\gamma-1}=2,\qquad R^\gamma=8=2R,\qquad L=0.
\end{equation}
The outer annulus degenerates and the logarithmic formula is undefined.  If $R=5$ and $\gamma=3/2$, however,
\begin{equation}\label{ch08:eq:valid-cutoff-example}
 R^{\gamma-1}=\sqrt5>2,
 \qquad L=\log\frac{5\sqrt5}{10}=\log\frac{\sqrt5}{2}>0,
\end{equation}
so the cutoff is well-defined.  At $d=2R=10$, both transition formulas give $1/2$, and the outer gradient has magnitude $(2dL)^{-1}$.

For fixed $\gamma>1$ and $R\to\infty$, $L/((\gamma-1)\log R)\to1$.  If $\gamma$ is allowed to vary, this asymptotic need not be uniform; the parameter restriction must be checked before using any uniform-in-$\gamma$ statement.
\end{example}

\subsection{Weighted Stability and Cutoff Smoothing}

\begin{proposition}\label{ch08:ac:weighted-stability}
Let $M$ be a smooth properly immersed two-sided stable minimal hypersurface and let $q_\delta=w_\delta^{1/2}$.  For a smooth function $u$, set $\Psi=\Psi_{R,\gamma}$ and define
\begin{align}
 \mathcal G_{R,\gamma}(u)&=\int_Mw_\delta\Psi^2|\nabla_Mu|^2\,d\mu,\label{ch08:ac:weighted-G}\\
 \mathcal C_{R,\gamma}(u)&=\int_Mw_\delta u^2|\nabla_M\Psi|^2\,d\mu,\label{ch08:ac:weighted-C}\\
 \mathcal W_{R,\gamma}(u)&=\delta^2\int_Mw_\delta u^2\Psi^2\frac{d^2}{(1+d^2)^2}\,d\mu.\label{ch08:ac:weighted-W}
\end{align}
Then, for every $\varepsilon\in(0,1)$,
\begin{align}
 \int_M|A|^2u^2\Psi^2w_\delta\,d\mu
 \le{}&(1+2\varepsilon)\mathcal G_{R,\gamma}(u)\notag\\
 &+(2+\varepsilon^{-1})\mathcal C_{R,\gamma}(u)
 +(2+\varepsilon^{-1})\mathcal W_{R,\gamma}(u).
 \label{ch08:ac:weighted-stability-inequality}
\end{align}
\end{proposition}

\begin{proof}
Properness makes $M\cap\overline B_{R^\gamma}(o)$ compact, so $u\Psi q_\delta$ is compactly supported in $M$.  Stability applies to this compactly supported Lipschitz test function by the following explicit approximation.  Put $\varphi=u\Psi q_\delta$ and choose a bounded smooth domain $\Omega\Subset M$ containing a neighborhood of its compact support.  On $\Omega$, $q_\delta$ and $w_\delta$ are smooth and bounded above and below by positive constants.
Mollification in local coordinate charts, with a fixed finite partition of unity, produces $\varphi_j\in C_c^\infty(\Omega)$ such that
\begin{equation}\label{ch08:eq:approx-H1}
 \varphi_j\to\varphi\quad\text{in }H^1(\Omega),
 \qquad
 \varphi_j\to\varphi\quad\text{uniformly}.
\end{equation}
Because $|A|$ is smooth on $M$ and $\overline\Omega$ is compact, $\sup_{\overline\Omega}|A|$ is finite.  Therefore
\begin{equation}\label{ch08:eq:approx-stability-left}
 \int_M|A|^2\varphi_j^2\chHdd\mu
 \longrightarrow\int_M|A|^2\varphi^2\chHdd\mu,
\end{equation}
while $H^1$ convergence gives
\begin{equation}\label{ch08:eq:approx-stability-right}
 \int_M|\nabla\varphi_j|^2\chHdd\mu
 \longrightarrow\int_M|\nabla\varphi|^2\chHdd\mu.
\end{equation}
Applying the smooth stability inequality to each $\varphi_j$ and passing to the limit yields the inequality for $\varphi$.

The weighted version follows by multiplying the local $H^1$ norms by the bounded weights.  The product rule gives
\begin{equation}\label{ch08:ac:weighted-product-gradient}
 \nabla_M(u\Psi q_\delta)
 =q_\delta\Psi\nabla_Mu+uq_\delta\nabla_M\Psi+u\Psi\nabla_Mq_\delta.
\end{equation}
Since
\begin{equation}\label{ch08:ac:weighted-q-gradient}
 \nabla_Mq_\delta=-\delta\frac{d}{1+d^2}q_\delta\nabla_Md,
\end{equation}
squaring \eqref{ch08:ac:weighted-product-gradient} produces three square terms and three cross terms.  The square terms are
\begin{equation}\label{ch08:ac:weighted-square-terms}
 w_\delta\Psi^2|\nabla_Mu|^2+u^2w_\delta|\nabla_M\Psi|^2
 +u^2\Psi^2|\nabla_Mq_\delta|^2.
\end{equation}
For the cross terms, Young's inequality yields
\begin{align}
 2|u|\Psi w_\delta|\langle\nabla u,\nabla\Psi\rangle|
 &\le\varepsilon w_\delta\Psi^2|\nabla u|^2
 +\varepsilon^{-1}u^2w_\delta|\nabla\Psi|^2,\label{ch08:ac:weighted-cross-1}\\
 2|u|\Psi^2q_\delta|\langle\nabla u,\nabla q_\delta\rangle|
 &\le\varepsilon w_\delta\Psi^2|\nabla u|^2
 +\varepsilon^{-1}u^2\Psi^2|\nabla q_\delta|^2,\label{ch08:ac:weighted-cross-2}\\
 2u^2\Psi q_\delta|\langle\nabla\Psi,\nabla q_\delta\rangle|
 &\le u^2w_\delta|\nabla\Psi|^2+u^2\Psi^2|\nabla q_\delta|^2.\label{ch08:ac:weighted-cross-3}
\end{align}
The actual weight-gradient square contains $|\nabla_Md|^2\le1$, so it is majorized by $\mathcal W_{R,\gamma}$.  Adding all terms gives \eqref{ch08:ac:weighted-stability-inequality}.
\end{proof}

Fix $R,\gamma$ as in the condition $R^{\gamma-1}>2$, and let $\psi:\chHR\to[0,1]$ be the even extension of $d\mapsto\Psi_{R,\gamma}(d)$:
\begin{equation}\label{ch08:eq:radial-cutoff-extension}
 \psi(t)=\Psi_{R,\gamma}(|t|),\qquad t\in\chHR.
\end{equation}
It is bounded Lipschitz and compactly supported.  Choose an even nonnegative $\eta\in C_c^\infty((-1,1))$ with $\int\eta=1$, and set $\eta_\varepsilon(t)=\varepsilon^{-1}\eta(t/\varepsilon)$.  Define
\begin{equation}\label{ch08:eq:cutoff-mollification}
 \psi_\varepsilon(t)=(\eta_\varepsilon*\psi)(t)
 =\int_\chHR\psi(t-s)\eta_\varepsilon(s)\chHdd s.
\end{equation}
The following properties follow directly from this formula.

\begin{proposition}\label{ch08:prop:cutoff-smoothing}
For every $\varepsilon>0$, $\psi_\varepsilon$ is smooth, even, and satisfies $0\le\psi_\varepsilon\le1$.  Its support is contained in $[-R^\gamma-\varepsilon,R^\gamma+\varepsilon]$.  Moreover,
\begin{align}
 \psi_\varepsilon&\to\psi\quad\text{uniformly on }\chHR,\label{ch08:eq:cutoff-uniform-convergence}\\
 \psi_\varepsilon'&\to\psi'\quad\text{in }L^p_{\mathrm{loc}}(\chHR)
 \quad(1\le p<\infty).\label{ch08:eq:cutoff-derivative-convergence}
\end{align}
After passing to a subsequence, the derivatives also converge almost everywhere.  More precisely, for the present piecewise-smooth profile,
\begin{equation}\label{ch08:eq:cutoff-pointwise-derivative}
 \psi_\varepsilon'(t)\longrightarrow\psi'(t)
 \qquad\left(t\notin\{0,\pm R,\pm2R,\pm R^\gamma\}\right),
\end{equation}
and $\psi_\varepsilon'(0)=0$ for every $\varepsilon$.

In addition, let $M$ be a smooth properly immersed hypersurface, let $\mu=\HH^n\llcorner M$, let $\Psi_\varepsilon(x)=\psi_\varepsilon(|x-o|)$, and assume that the three interface spheres $\{d=R\}$, $\{d=2R\}$, and $\{d=R^\gamma\}$ are $\mu$-null.  Then $\Psi_\varepsilon$ is smooth in the ambient space, and the weighted stability left-hand side together with the three energies $\mathcal G_{R,\gamma}$, $\mathcal C_{R,\gamma}$, and $\mathcal W_{R,\gamma}$ evaluated at $\Psi_\varepsilon$ converge to their counterparts for $\Psi$ as $\varepsilon\downarrow0$.
\end{proposition}

\begin{proof}
Smoothness follows by differentiating under the integral.  Evenness follows because $\psi$ and $\eta$ are even:
\begin{equation}\label{ch08:eq:even-mollifier}
 \psi_\varepsilon(-t)=\int\psi(-t-s)\eta_\varepsilon(s)\chHdd s
 =\int\psi(t-u)\eta_\varepsilon(u)\chHdd u=\psi_\varepsilon(t).
\end{equation}
The bounds $0\le\psi_\varepsilon\le1$ follow from $0\le\psi\le1$ and the unit mass of $\eta_\varepsilon$.  If $|t|>R^\gamma+\varepsilon$, every $t-s$ sampled by the mollifier has modulus greater than $R^\gamma$, so $\psi_\varepsilon(t)=0$.

If $L_\psi$ is the Lipschitz constant of $\psi$, then
\begin{equation}\label{ch08:eq:cutoff-uniform-estimate}
 |\psi_\varepsilon(t)-\psi(t)|
 \le\int|\psi(t-s)-\psi(t)|\eta_\varepsilon(s)\chHdd s
 \le L_\psi\varepsilon,
\end{equation}
which proves uniform convergence.  Since $\psi'$ is bounded and compactly supported, its mollifications converge to $\psi'$ in every finite local $L^p$ norm.  Almost-everywhere convergence for a subsequence is a general consequence of $L^p$ convergence.

For the stronger pointwise statement, differentiate the convolution and use the unit mass of $\eta_\varepsilon$:
\begin{equation}\label{ch08:eq:cutoff-derivative-difference}
 \psi_\varepsilon'(t)-\psi'(t)
 =\int_{-\varepsilon}^{\varepsilon}
 (\psi'(t-s)-\psi'(t))\eta_\varepsilon(s)\chHdd s.
\end{equation}
Outside the indicated interfaces, $\psi'$ is continuous on a fixed neighborhood of $t$.  The integrand therefore tends to zero uniformly for $|s|\le\varepsilon$, proving \eqref{ch08:eq:cutoff-pointwise-derivative}.  At $t=0$, evenness gives $\psi_\varepsilon'(0)=0$.  The same convolution formula also gives the $\varepsilon$-independent bound
\begin{equation}\label{ch08:eq:cutoff-derivative-uniform-bound}
 |\psi_\varepsilon'(t)|\le L_\psi.
\end{equation}

Because $\psi_\varepsilon$ is even and smooth, the ambient function
\begin{equation}\label{ch08:eq:ambient-smooth-cutoff}
 \Psi_\varepsilon(x)=\psi_\varepsilon(|x-o|)
\end{equation}
is smooth also at $x=o$.  Indeed, an even smooth function of $t$ has vanishing odd derivatives at zero and can be written as a smooth function of $t^2$.

For the energy limits, one additional measure-theoretic point must be addressed.  Convergence in $L^p_{\mathrm{loc}}(\chHR)$ or ambient almost-everywhere convergence does not by itself imply convergence $\|V\|$-almost everywhere: a hypersurface is null for ambient Lebesgue measure.  We therefore use the explicit interface set
\begin{equation}\label{ch08:eq:cutoff-interface-set}
 \mathcal I_R=\{x:d(x)\in\{R,2R,R^\gamma\}\}
\end{equation}
and assume that $\mu(\mathcal I_R\cap M)=0$, where $d\mu=d\HH^n\llcorner M$.  For a locally finite measure, only countably many radii can carry positive spherical measure.  Thus, when smoothing is desired, an arbitrarily nearby admissible radius can be chosen so that the three interfaces are $\mu$-null.  The general proof of Proposition \ref{ch08:ac:weighted-stability} does not need this generic-radius choice because it directly admits the Lipschitz test function.

Assume now that $M$ is properly immersed and that the interfaces are $\mu$-null.  For $0<\varepsilon\le1$, every approximant is supported in the fixed ambient ball $\overline B_{R^\gamma+1}(o)$, whose intersection with $M$ is compact.  Moreover,
\begin{align}
 \nabla_M\Psi_\varepsilon
 &=\psi_\varepsilon'(d)\nabla_Md,\label{ch08:eq:mollified-tangential-gradient}\\
 |\nabla_M\Psi_\varepsilon|
 &\le L_\psi|\nabla_Md|\le L_\psi.
 \label{ch08:eq:mollified-tangential-bound}
\end{align}
Away from $\mathcal I_R$, equation \eqref{ch08:eq:cutoff-pointwise-derivative} gives $\nabla_M\Psi_\varepsilon\to\nabla_M\Psi$.  All the coefficients $u^2w_\delta$, $|\nabla u|^2w_\delta$, and $|A|^2u^2w_\delta$ are bounded on the fixed compact support.  Dominated convergence therefore gives
\begin{align}
 \mathcal G_{R,\gamma}^{(\varepsilon)}(u)&\to\mathcal G_{R,\gamma}(u),
 \label{ch08:eq:G-mollified-limit}\\
 \mathcal C_{R,\gamma}^{(\varepsilon)}(u)&\to\mathcal C_{R,\gamma}(u),
 \label{ch08:eq:C-mollified-limit}\\
 \mathcal W_{R,\gamma}^{(\varepsilon)}(u)&\to\mathcal W_{R,\gamma}(u),
 \label{ch08:eq:W-mollified-limit}\\
 \int_M|A|^2u^2\Psi_\varepsilon^2w_\delta\,d\mu
 &\to\int_M|A|^2u^2\Psi^2w_\delta\,d\mu.
 \label{ch08:eq:stability-left-mollified-limit}
\end{align}
For the cutoff energy, the uniform bound \eqref{ch08:eq:mollified-tangential-bound} dominates both squared gradients; there is no appeal to ambient $L^2$ convergence on the measure-zero hypersurface.  The other limits use uniform convergence of $\Psi_\varepsilon$ and its square.

Applying stability to $u\Psi_\varepsilon q_\delta$ and using \eqref{ch08:eq:G-mollified-limit}--\eqref{ch08:eq:stability-left-mollified-limit} thus yields the weighted stability inequality of Proposition \ref{ch08:ac:weighted-stability} under the interface-null assumption.  At the original, possibly nongeneric scale, the Lipschitz approximation in the proof of Proposition \ref{ch08:ac:weighted-stability} gives the same inequality without that assumption.  The smoothing argument uses convergence of the energies rather than identical gradient supports or pointwise gradient bounds for $\Psi_\varepsilon$ and $\Psi$.
\end{proof}

\begin{corollary}\label{ch08:ac:three-error-roles}
The cutoff error $\mathcal C_{R,\gamma}$ splits exactly into the inner and outer annular integrals in Proposition \ref{ch08:ac:cutoff-energy}.  The weight error satisfies
\begin{equation}\label{ch08:ac:weight-error-lift}
 \mathcal W_{R,\gamma}(u)
 \le\delta^2\int_Mu^2\Psi^2w_{\delta+1}\,d\mu.
\end{equation}
\end{corollary}

\begin{proof}
The first assertion is Proposition \ref{ch08:ac:cutoff-energy}.  The second follows from $d^2/(1+d^2)^2\le(1+d^2)^{-1}$ and $w_{\delta+1}=w_\delta/(1+d^2)$.
\end{proof}

\subsection{Dyadic Annuli and Cutoff Tails}

\begin{proposition}\label{ch08:prop:dyadic-regimes}
Let $\mu$ satisfy $\mu(B_R(o))\le\Lambda R^n$ for every $R>0$, denoted by $\mu\in\EVG(\Lambda)$, and let $A_k=\{2^k\le d<2^{k+1}\}$.  The weighted annular mass is at most $2^n\Lambda2^{(n-2\delta)k}$.  Consequently, the partial sums grow geometrically when $0<\delta<n/2$, linearly in the number of dyadic annuli when $\delta=n/2$, and have exponentially decaying tails when $\delta>n/2$.  The subcritical power is sharp on planes through the origin.
\end{proposition}

\begin{proof}
Fix $o=0$ and define
\begin{equation}\label{ch08:eq:dyadic-annuli-final}
 A_k=\{x:2^k\le d(x)<2^{k+1}\},\qquad k\ge0.
\end{equation}
On $A_k$, $1+d^2\ge2^{2k}$, hence $w_\delta\le2^{-2\delta k}$.  Write $\mu\in\EVG(\Lambda)$ when $\mu(B_R(o))\le\Lambda R^n$ for every $R>0$.  If $\mu\in\EVG(\Lambda)$, then
\begin{equation}\label{ch08:eq:dyadic-mass-final}
 \mu(A_k)\le\mu(B_{2^{k+1}})\le2^n\Lambda2^{nk}.
\end{equation}
Consequently,
\begin{equation}\label{ch08:eq:dyadic-weighted-basic}
 \int_{A_k}w_\delta\chHdd\mu
 \le2^n\Lambda2^{(n-2\delta)k}.
\end{equation}
This single estimate displays all three parameter regimes.

For a function $u$ satisfying $|u|\le U_k$ on $A_k$, the same argument gives
\begin{equation}\label{ch08:eq:dyadic-function-basic}
 \int_{A_k}u^2w_\delta\chHdd\mu
 \le2^n\Lambda U_k^2 2^{(n-2\delta)k}.
\end{equation}
The estimates are measure-theoretic and require neither smoothness nor stability.

If $0<\delta<n/2$, put $p=n-2\delta>0$.  Summing \eqref{ch08:eq:dyadic-weighted-basic} gives
\begin{align}
 \int_{B_{2^K}\setminus B_1}w_\delta\chHdd\mu
 &\le2^n\Lambda\sum_{k=0}^{K-1}2^{pk}\notag\\
 &=2^n\Lambda\frac{2^{pK}-1}{2^p-1}.
 \label{ch08:eq:dyadic-subcritical-sum}
\end{align}
Thus the weighted mass in $B_{2^K}$ grows at most like a constant times $2^{pK}$, in agreement with Theorem \ref{ch08:ac:density-equivalence}.  The central ball contributes at most $\Lambda$, so no differentiability of the distribution function is needed.

For a plane through the origin, the order is sharp.  On $A_k$,
\begin{equation}\label{ch08:eq:dyadic-plane-weight-lower}
 w_\delta\ge(1+2^{2k+2})^{-\delta}
 \ge2^{-\delta}2^{-2\delta(k+1)},
\end{equation}
while
\begin{equation}\label{ch08:eq:dyadic-plane-annulus-volume}
 \HH^n(P\cap A_k)=\omega_n(2^{n(k+1)}-2^{nk})
 =\omega_n(2^n-1)2^{nk}.
\end{equation}
Therefore the annular weighted mass is bounded below by a positive constant times $2^{(n-2\delta)k}$.  The geometric-series estimate cannot be improved to a lower power for all measures in the class.

At $\delta=n/2$, \eqref{ch08:eq:dyadic-weighted-basic} becomes
\begin{equation}\label{ch08:eq:dyadic-critical-annulus}
 \int_{A_k}w_{n/2}\chHdd\mu\le2^n\Lambda.
\end{equation}
Hence $K$ annuli contribute at most $2^n\Lambda K$.  Since $K=\log(2^K)/\log2$, this is the dyadic form of logarithmic growth.

For $\delta>n/2$, the terms have negative exponent and form a convergent geometric series.  For every $K\ge0$,
\begin{align}
 \int_{d\ge2^K}w_\delta\chHdd\mu
 &\le2^n\Lambda\sum_{k=K}^\infty2^{(n-2\delta)k}\notag\\
 &=\frac{2^n\Lambda}{1-2^{n-2\delta}}2^{(n-2\delta)K}.
 \label{ch08:eq:dyadic-supercritical-tail}
\end{align}
Taking $K=0$ and adding $\mu(B_1)\le\Lambda$ gives a second proof of global weighted integrability, with an explicit dyadic constant different from but comparable to Proposition \ref{ch08:ac:supercritical-density}.
\end{proof}

\begin{corollary}\label{ch08:cor:dyadic-cutoff-tails}
Suppose $\mu\in\EVG(\Lambda)$ and $|u|\le U_k$ on $A_k$.  On outer dyadic annuli, the weighted integrand $u^2w_\delta d^{-2}$ is bounded by $2^n\Lambda U_k^2 2^{(n-2\delta-2)k}$.  If $U_k$ is bounded and $\delta>n/2-1$, the outer cutoff series converges and carries the factor $L^{-2}$.  At equality, convergence requires additional decay of $U_k$.  The inner cutoff at $R=2^K$ has exponent $n-2\delta-2$ for bounded $u$.
\end{corollary}

\begin{proof}
Consider the integrand in \eqref{ch08:ac:Cout-exact}.  On $A_k$, $d^{-2}\le2^{-2k}$.  If $|u|\le U_k$ on $A_k$, then
\begin{equation}\label{ch08:eq:dyadic-outer-annulus}
 \int_{A_k}u^2w_\delta d^{-2}\chHdd\mu
 \le2^n\Lambda U_k^2 2^{(n-2\delta-2)k}.
\end{equation}
Suppose $2R=2^K$ and sum over $k\ge K$.  The outer cutoff error is bounded by
\begin{equation}\label{ch08:eq:dyadic-Cout-sum}
 \mathcal C_{\mathrm{out}}
 \le\frac{2^n\Lambda}{4L^2}
 \sum_{k=K}^\infty U_k^2 2^{(n-2\delta-2)k}.
\end{equation}
If $U_k$ is uniformly bounded and $\delta>n/2-1$, the geometric series converges and
\begin{equation}\label{ch08:eq:dyadic-Cout-convergent}
 \mathcal C_{\mathrm{out}}
 \le\frac{C(n,\delta,\Lambda)\sup_kU_k^2}{L^2}
 2^{(n-2\delta-2)K}.
\end{equation}
This gives a genuine weighted-integrability threshold $\delta>n/2-1$ for bounded $u$.  It does not contradict the compact embedding theorem, which uses the zero-order weighted norm and requires no such threshold.

At $\delta=n/2-1$, the exponent is zero and bounded $U_k$ give a harmonic rather than geometric series.  Convergence then requires additional decay of $U_k$.  For example, $U_k^2\le C(k+1)^{-1-\varepsilon}$ with $\varepsilon>0$ suffices.  This is a more precise condition than merely asserting a critical-index identity.

On an inner annulus with $R=2^K$, the estimate \eqref{ch08:ac:Cin-exact} can be localized.  For bounded $u$,
\begin{equation}\label{ch08:eq:dyadic-Cin-annulus}
 \mathcal C_{\mathrm{in}}(2^K,u)
 \le C(n,\delta,\Lambda)2^{-2K}2^{(n-2\delta)K}
 =C2^{(n-2\delta-2)K}.
\end{equation}
The exponent is exactly the one obtained by direct polar integration on a plane.  It tends to zero when $\delta>n/2-1$, remains of order one at equality, and can grow below equality.  The dyadic and polar calculations therefore agree on both the exponent and the critical case.
\end{proof}

\begin{remark}
For $u=|A|$, the annular algebra requires a geometric curvature bound.  For example, $|A|\le Cd^{-1}$ permits $U_k=C2^{-k}$ and gives the exponent $n-2\delta-2$ in the weighted $L^2$ series.  Algebraic convergence of a weighted series, the geometric curvature input, and compactness of a Sobolev embedding are therefore three distinct statements.
\end{remark}

\section{Curvature Integrability and Structural Regularity}\label{ch08:section:weighted-space-basic-properties}

\subsection{Pointwise Curvature Decay}

\begin{proposition}\label{ch08:ac:curvature-decay}
Let $M^n\to\chHR^{n+1}$ be a smooth properly immersed two-sided stable minimal hypersurface with $2\le n\le6$ and Euclidean volume growth.  Then there is a constant $C=C(n,M)$ such that
\begin{equation}\label{ch08:ac:curvature-pointwise}
 |A|(x)\le\frac{C}{1+d(x)},\qquad x\in M.
\end{equation}
\end{proposition}

\begin{proof}
Let $\Lambda$ be a Euclidean volume-growth constant for $M$, so that
\begin{equation}\label{ch08:ac:decay-volume-input}
 \HH^n(M\cap B_\rho(o))\le\Lambda\rho^n\qquad(\rho>0).
\end{equation}
Fix $x\in M$ and write $r=d(x)$.  For $r>0$, we apply Bellettini's Theorem 2 \cite{ch10:Bellettini2025} with center $x$, outer radius $2r$, and inner radius $r/4$.  Its parameter $R$ in the notation of that theorem is therefore $R=r/2$, because its outer ball is $B_{4R}(x)=B_{2r}(x)$.  The required mass quotient is estimated by
\begin{align}
 \frac{\HH^n(M\cap B_{2r}(x))}{(2r)^n}
 &\le\frac{\HH^n(M\cap B_{3r}(o))}{(2r)^n}\notag\\
 &\le\Lambda\frac{(3r)^n}{(2r)^n}
 =\left(\frac32\right)^n\Lambda.
 \label{ch08:ac:decay-mass-quotient}
\end{align}
Thus the smallness-free interior estimate supplies $\beta=\beta(n,(3/2)^n\Lambda)$ such that
\begin{equation}\label{ch08:ac:decay-interior-applied}
 \sup_{M\cap B_{r/4}(x)}|A|\le\frac{\beta}{r/2}=\frac{2\beta}{r}.
\end{equation}
Since $x$ belongs to the ball on the left, this gives $|A|(x)\le2\beta/r$.  In particular, for $r\ge1$,
\begin{equation}\label{ch08:ac:decay-large-scale}
 |A|(x)\le\frac{2\beta}{r}\le\frac{4\beta}{1+r}.
\end{equation}

It remains to treat the bounded region.  Because the immersion is proper, $M\cap\overline B_1(o)$ is compact.  Smoothness therefore gives
\begin{equation}\label{ch08:ac:decay-compact-part}
 C_0:=\sup_{x\in M\cap\overline B_1(o)}(1+d(x))|A|(x)<\infty.
\end{equation}
Taking $C=\max\{4\beta,C_0\}$ and combining \eqref{ch08:ac:decay-large-scale} with \eqref{ch08:ac:decay-compact-part} proves \eqref{ch08:ac:curvature-pointwise}.  The constant depends on $n$ and $\Lambda$, and on the compact-region bound; it is independent of the point $x$ and of the radius $r$ used in the argument.
\end{proof}

\subsection{Weighted Curvature Integrability and Tails}

\begin{theorem}\label{ch08:ac:curvature-Lp}
Let $M^n\to\chHR^{n+1}$ be a smooth properly immersed two-sided stable minimal hypersurface with $2\le n\le6$ and Euclidean volume growth.  Let $p\ge2$ and $\delta>0$ satisfy
\begin{equation}\label{ch08:ac:curvature-Lp-condition}
 n-2\delta-p<0.
\end{equation}
Then there is $C=C(n,p,\delta,M)$ such that
\begin{equation}\label{ch08:ac:curvature-tail-global}
 \int_{d>R}|A|^p w_\delta\,d\mu
 \le C R^{n-2\delta-p},\qquad R\ge1,
\end{equation}
and in particular $\int_M|A|^p w_\delta\,d\mu<\infty$.  If $\delta>n/2-1$, this conclusion holds for every $p\ge2$.
\end{theorem}

\begin{proof}
Put
\begin{equation}\label{ch08:ac:tail-a-definition}
 a=n-2\delta-p<0.
\end{equation}
By Proposition \ref{ch08:ac:curvature-decay}, there is $C_A=C_A(n,M)$ such that $|A|(x)\le C_A(1+d(x))^{-1}$.  Let $\Lambda$ be the Euclidean volume-growth constant.  For $k\ge0$, define
\begin{equation}\label{ch08:ac:tail-annulus}
 A_k=\{x:2^k\le d(x)<2^{k+1}\}.
\end{equation}
On $A_k$, the curvature and weight estimates are
\begin{align}
 |A|^p&\le C_A^p(1+d)^{-p}\le C_A^p2^{-pk},
 \label{ch08:ac:tail-curvature-on-annulus}\\
 w_\delta&=(1+d^2)^{-\delta}\le2^{-2\delta k}.
 \label{ch08:ac:tail-weight-on-annulus}
\end{align}
Moreover,
\begin{equation}\label{ch08:ac:tail-annular-mass}
 \mu(A_k)\le\mu(B_{2^{k+1}}(o))
 \le\Lambda2^{(k+1)n}=2^n\Lambda2^{kn}.
\end{equation}
Combining \eqref{ch08:ac:tail-curvature-on-annulus}--\eqref{ch08:ac:tail-annular-mass} yields the dyadic form in Proposition \ref{ch08:prop:dyadic-regimes}, with the cutoff-tail counterpart recorded in Corollary \ref{ch08:cor:dyadic-cutoff-tails}:
\begin{equation}\label{ch08:ac:curvature-annulus-integral}
 \int_{A_k}|A|^p w_\delta\,d\mu
 \le C_A^p2^n\Lambda2^{(n-2\delta-p)k}
 =C_A^p2^n\Lambda2^{ak}.
\end{equation}

Now fix $R\ge1$ and set
\begin{equation}\label{ch08:ac:tail-k0}
 k_0=\lfloor\log_2R\rfloor,
 \qquad 2^{k_0}\le R<2^{k_0+1}.
\end{equation}
The region $\{d>R\}$ is contained in $\bigcup_{k\ge k_0}A_k$.  Since $a<0$, the geometric series converges, and \eqref{ch08:ac:curvature-annulus-integral} gives
\begin{align}
 \int_{d>R}|A|^p w_\delta\,d\mu
 &\le C_A^p2^n\Lambda\sum_{k=k_0}^{\infty}2^{ak}\notag\\
 &=C_A^p2^n\Lambda\frac{2^{ak_0}}{1-2^a}.
 \label{ch08:ac:curvature-geometric-tail}
\end{align}
From $k_0>\log_2R-1$ and $a<0$, we obtain
\begin{equation}\label{ch08:ac:tail-k0-to-R}
 2^{ak_0}\le2^{-a}R^a.
\end{equation}
Substituting this bound into \eqref{ch08:ac:curvature-geometric-tail} proves the explicit bound
\begin{equation}\label{ch08:ac:curvature-tail-constant}
 \int_{d>R}|A|^p w_\delta\,d\mu
 \le\frac{C_A^p2^{n-a}\Lambda}{1-2^a}R^{n-2\delta-p}.
\end{equation}
This proves \eqref{ch08:ac:curvature-tail-global}, with convergence guaranteed by the strict inequality $a<0$.

For global integrability, take $R=1$ in \eqref{ch08:ac:curvature-tail-constant}.  The remaining region $M\cap\overline B_1(o)$ is compact by properness, and $|A|^p w_\delta$ is continuous there.  Hence
\begin{equation}\label{ch08:ac:curvature-global-split}
 \int_M|A|^p w_\delta\,d\mu
 =\int_{d\le1}|A|^p w_\delta\,d\mu
 +\int_{d>1}|A|^p w_\delta\,d\mu<\infty.
\end{equation}
Finally, if $\delta>n/2-1$, then
\begin{equation}\label{ch08:ac:curvature-delta-two-regime}
 n-2\delta-2<0,
 \qquad a=n-2\delta-2-(p-2)\le n-2\delta-2<0
\end{equation}
for every $p\ge2$.  Thus the same proof applies throughout that range of $\delta$.
\end{proof}

\subsection{Curvature Cutoff Errors}

\begin{corollary}\label{ch08:ac:curvature-cutoff-errors}
Under the hypotheses of Theorem \ref{ch08:ac:curvature-Lp} with $p=2$ and $\delta>n/2-1$, the weighted inner and outer cutoff energies with $u=|A|$ satisfy
\begin{align}
 \mathcal C_{\mathrm{in}}(R,|A|)&\le C R^{n-2\delta-4},\label{ch08:ac:curvature-Cin}\\
 \mathcal C_{\mathrm{out}}(R,\gamma,|A|)
 &\le C\frac{R^{n-2\delta-4}}{L(R,\gamma)^2}.\label{ch08:ac:curvature-Cout}
\end{align}
Both tend to zero as $R\to\infty$.
\end{corollary}

\begin{proof}
By Corollary \ref{ch08:ac:three-error-roles}, the cutoff energy separates into the inner and outer annular terms.  Put $a=n-2\delta-2<0$ and let $\Lambda$ be the Euclidean volume-growth constant.  Proposition \ref{ch08:ac:curvature-decay} gives $|A|\le C_A(1+d)^{-1}$.  For the inner term, the exact gradient formula and the annular mass bound yield
\begin{align}
 \mathcal C_{\mathrm{in}}(R,|A|)
 &\le\frac{C_A^2}{4R^2}\int_{R<d<2R}d^{-2}w_\delta\,d\mu\notag\\
 &\le\frac{C_A^2}{4}R^{-4-2\delta}\mu(B_{2R}(o))
 \le C_A^22^{n-2}\Lambda R^{n-2\delta-4}.
 \label{ch08:ac:curvature-Cin-expanded}
\end{align}
For the outer term, set $B_k=\{2^kR<d\le2^{k+1}R\}$ for $k\ge1$.  The logarithmic gradient and the same curvature decay give
\begin{align}
 \mathcal C_{\mathrm{out}}(R,\gamma,|A|)
 &\le\frac{C_A^2}{4L^2}\int_{d>2R}d^{-4}w_\delta\,d\mu\notag\\
 &\le\frac{C_A^2}{4L^2}\sum_{k=1}^{\infty}
 \int_{B_k}d^{-4}w_\delta\,d\mu\notag\\
 &\le C_A^22^{n-2}\Lambda L^{-2}
 \sum_{k=1}^{\infty}(2^kR)^{n-2\delta-2}.
 \label{ch08:ac:curvature-Cout-dyadic-expanded}
\end{align}
The last exponent is $a<0$, so the geometric series converges.  Evaluating it proves
\begin{equation}\label{ch08:ac:curvature-Cout-expanded-final}
 \mathcal C_{\mathrm{out}}(R,\gamma,|A|)
 \le C_A^22^{n-2}\Lambda\frac{2^a}{1-2^a}
 \frac{R^{n-2\delta-4}}{L^2}.
\end{equation}
The powers of $R$ in \eqref{ch08:ac:curvature-Cin-expanded} and \eqref{ch08:ac:curvature-Cout-expanded-final} are negative, and the constants are independent of $R$ and $\gamma$.  This proves the asserted decay.
\end{proof}

\subsection{Structural Allard Regularity}

\begin{theorem}\label{ch08:ac:weighted-Allard}
Let $V$ be a stable stationary integral $n$-varifold satisfying the $\alpha$-Structural Hypothesis for some $\alpha\in(0,1/2)$, and let $0<\delta<n/2$.  Then:
\begin{enumerate}
 \item if $n\le6$, $V$ is a smooth embedded hypersurface with constant positive integer multiplicity on each component;
 \item if $n=7$, $\sing V$ is discrete;
 \item if $n\ge8$, $\dim_{\mathcal H}\sing V\le n-7$.
\end{enumerate}
Moreover, at every scale $R>0$,
\begin{equation}\label{ch08:ac:weighted-inner-Allard}
 \frac{\|V\|(B_R(o))}{\omega_nR^n}
 \le\frac{(1+R^2)^\delta}{\omega_n}D_{\mathrm{in},\delta}(R).
\end{equation}
Thus, for a fixed scale $R$ and $\varepsilon_A>0$, the condition
\begin{equation}\label{ch08:ac:weighted-inner-Allard-smallness}
 \frac{(1+R^2)^\delta}{\omega_n}D_{\mathrm{in},\delta}(R)
 \le1+\varepsilon_A
\end{equation}
implies $\|V\|(B_R(o))\le(1+\varepsilon_A)\omega_nR^n$.
\end{theorem}

\begin{proof}
The regularity statements are Wickramasekera's Regularity and Compactness Theorem \cite{ch10:Wick2014}.  The comparison \eqref{ch08:ac:weighted-inner-Allard} follows from $w_\delta\ge(1+R^2)^{-\delta}$ on $B_R(o)$ and division by $\omega_nR^n$.  Substituting \eqref{ch08:ac:weighted-inner-Allard-smallness} into \eqref{ch08:ac:weighted-inner-Allard} gives the displayed mass bound used in Allard's small-mass hypothesis \cite{ch08:SimonGMT2014}.
\end{proof}
\begin{remark}
The factor $(1+R^2)^\delta$ is part of the scale normalization.  The outer density has a different small-scale power and serves instead as a large-scale control.  For arbitrary $\varepsilon_A>0$, the displayed conclusion is only a mass bound.  No Allard regularity conclusion is drawn unless $\varepsilon_A$ is chosen to satisfy the external smallness requirement and all remaining hypotheses of that theorem are verified.
\end{remark}

\subsection{Multiplicity Quantization}

\begin{proposition}\label{ch08:ac:multiplicity-quantization}
For an affine hyperplane $P$ through $o$ and an integer $m\ge1$,
\begin{equation}\label{ch08:ac:multiplicity-density}
 \Theta_\delta(\|v(P,m)\|,o)
 =m\frac{n\omega_n}{n-2\delta},
 \qquad0<\delta<n/2.
\end{equation}
Consequently, the flat multiplicity spectrum is exactly the sequence $m\,n\omega_n/(n-2\delta)$, with no additional gap constant required.
\end{proposition}

\begin{proof}
The exact cone-density formula \eqref{ch08:ac:cone-global-density} gives the case $m=1$.  Every weighted integral and both normalized densities are linear in $m$, proving \eqref{ch08:ac:multiplicity-density}.
\end{proof}

\section{Rigidity and Full Multiplicity Classification}\label{ch08:section:rigidity-theorems-sharpness}

\subsection{Stability--Simons Cutoff Inequality}

\begin{theorem}\label{ch08:ac:ssy-cutoff}
Let $M^n$ be a smooth two-sided stable minimal hypersurface in $\chHR^{n+1}$ with $n\ge2$, and let
\begin{equation}\label{ch08:ac:p-range}
 2\le p<2+\sqrt{\frac2n}.
\end{equation}
For every compactly supported Lipschitz cutoff $\Psi$ with $0\le\Psi\le1$, there is a constant $C=C(n,p)$ such that
\begin{equation}\label{ch08:ac:ssy-cutoff-inequality}
 \int_M|A|^{2p}\Psi^{2p}\,d\mu
 \le C(n,p)\int_M|A|^{2p-2}\Psi^{2p-2}|\nabla\Psi|^2\,d\mu.
\end{equation}
\end{theorem}

\begin{proof}
We use the positive regularization $u_\tau=(|A|^2+\tau^2)^{1/2}$ with constants independent of $\tau$, so the estimate also includes the zero set of $|A|$.  We first regularize the curvature, then combine stability with the Simons inequality, and finally pass to the limit.  Write $u=|A|$ and, for $\tau>0$, set
\begin{equation}\label{ch08:ac:ssy-regularized-u}
 u_\tau=(u^2+\tau^2)^{1/2},\qquad
 \nabla u_\tau=\frac{\nabla(u^2)}{2u_\tau}.
\end{equation}
The Simons identity for a minimal hypersurface gives
\begin{equation}\label{ch08:ac:ssy-f-identity}
 \tfrac12\Delta(u^2)=|\nabla A|^2-u^4.
\end{equation}
Differentiating $u_\tau^2=u^2+\tau^2$ and using \eqref{ch08:ac:ssy-f-identity}, we obtain the smooth identity
\begin{align}
 u_\tau\Delta u_\tau
 &=\tfrac12\Delta(u^2)-|\nabla u_\tau|^2\notag\\
 &=|\nabla A|^2-u^4-|\nabla u_\tau|^2.
 \label{ch08:ac:ssy-regularized-laplacian}
\end{align}
On $\{u>0\}$, $|\nabla u_\tau|=(u/u_\tau)|\nabla u|\le|\nabla u|$.  Since $u_\tau^2-u^2=\tau^2$, the refined Kato inequality therefore yields
\begin{align}
 u_\tau\Delta u_\tau+u^2u_\tau^2
 &=|\nabla A|^2-|\nabla u_\tau|^2+\tau^2u^2\notag\\
 &\ge|\nabla A|^2-|\nabla u|^2
 \ge\frac2n|\nabla u|^2
 \ge\frac2n|\nabla u_\tau|^2.
 \label{ch08:ac:ssy-regularized-kato}
\end{align}
On $\{u=0\}$, $\nabla(u^2)=0$ and hence $\nabla u_\tau=0$; \eqref{ch08:ac:ssy-regularized-laplacian} gives $u_\tau\Delta u_\tau+u^2u_\tau^2=|\nabla A|^2\ge0$.  Thus \eqref{ch08:ac:ssy-regularized-kato} holds at every point.  The factor $u^2u_\tau^2$, rather than $u_\tau^4$, is essential: it is exactly the factor that appears when stability is applied to $u_\tau^\alpha\eta$.

Fix $\alpha\ge1$ and a compactly supported Lipschitz function $\eta$.  The compactly supported Lipschitz function $u_\tau^\alpha\eta$ is admissible in the stability inequality.  Indeed, on a bounded smooth domain containing its support, mollification gives compactly supported smooth functions converging in $H^1$ and uniformly, so both sides of the stability inequality pass to the limit.  Its first factor is smooth.  Define
\begin{align}
 E_\tau&=\int u_\tau^{2\alpha-2}|\nabla u_\tau|^2\eta^2,\label{ch08:ac:ssy-Etau}\\
 F_\tau&=\int u^2u_\tau^{2\alpha}\eta^2,\label{ch08:ac:ssy-Ftau}\\
 H_\tau&=\int u_\tau^{2\alpha}|\nabla\eta|^2,\label{ch08:ac:ssy-Htau}\\
 J_\tau&=\int u_\tau^{2\alpha-1}\eta|\nabla u_\tau||\nabla\eta|.
 \label{ch08:ac:ssy-Jtau}
\end{align}
Expanding the gradient of the stability test function gives
\begin{align}
 |\nabla(u_\tau^\alpha\eta)|^2
 ={}&\alpha^2u_\tau^{2\alpha-2}|\nabla u_\tau|^2\eta^2\notag\\
 &+2\alpha u_\tau^{2\alpha-1}\eta
 \langle\nabla u_\tau,\nabla\eta\rangle
 +u_\tau^{2\alpha}|\nabla\eta|^2.
 \label{ch08:ac:ssy-test-gradient}
\end{align}
Consequently, stability implies
\begin{equation}\label{ch08:ac:stability-alpha}
 F_\tau\le\alpha^2E_\tau+2\alpha J_\tau+H_\tau.
\end{equation}
For every $\delta\in(0,1)$, Young's inequality with a factor $\delta\alpha^2$ gives
\begin{equation}\label{ch08:ac:stability-EFH}
 2\alpha J_\tau\le\delta\alpha^2E_\tau+\delta^{-1}H_\tau,
 \qquad
 F_\tau\le(1+\delta)\alpha^2E_\tau+(1+\delta^{-1})H_\tau.
\end{equation}

Next, multiply \eqref{ch08:ac:ssy-regularized-kato} by $u_\tau^{2\alpha-2}\eta^2$ and integrate.  Writing
\begin{equation}\label{ch08:ac:ssy-signed-cross}
 K_\tau=\int u_\tau^{2\alpha-1}\eta
 \langle\nabla u_\tau,\nabla\eta\rangle,
\end{equation}
integration by parts produces
\begin{align}
 \int u_\tau^{2\alpha-1}\Delta u_\tau\,\eta^2
 ={}&-(2\alpha-1)\int u_\tau^{2\alpha-2}|\nabla u_\tau|^2\eta^2\notag\\
 &-2\int u_\tau^{2\alpha-1}\eta
 \langle\nabla u_\tau,\nabla\eta\rangle\notag\\
 ={}&-(2\alpha-1)E_\tau-2K_\tau.
 \label{ch08:ac:ssy-integration-by-parts}
\end{align}
There is no boundary term because $\eta$ has compact support.  Hence
\begin{equation}\label{ch08:ac:simons-integrated-alpha}
 (2\alpha-1+2/n)E_\tau\le F_\tau-2K_\tau.
\end{equation}
Cauchy--Schwarz and Young's inequality give
\begin{equation}\label{ch08:ac:ssy-cross-young}
 -2K_\tau\le2J_\tau\le2E_\tau^{1/2}H_\tau^{1/2}
 \le\varepsilon E_\tau+\varepsilon^{-1}H_\tau
\end{equation}
for every $\varepsilon>0$.  Set
\begin{equation}\label{ch08:ac:ssy-K0}
 K_0=2\alpha-1+\frac2n.
\end{equation}
If $0<\varepsilon<K_0$, substitution of \eqref{ch08:ac:ssy-cross-young} into \eqref{ch08:ac:simons-integrated-alpha} yields
\begin{equation}\label{ch08:ac:E-by-FH}
 E_\tau\le\frac1{K_0-\varepsilon}F_\tau
 +\frac{\varepsilon^{-1}}{K_0-\varepsilon}H_\tau.
\end{equation}
Combining \eqref{ch08:ac:stability-EFH} and \eqref{ch08:ac:E-by-FH}, we obtain
\begin{align}
 \left(1-\frac{(1+\delta)\alpha^2}{K_0-\varepsilon}\right)F_\tau
 \le{}&\left[1+\delta^{-1}
 +\frac{(1+\delta)\alpha^2\varepsilon^{-1}}{K_0-\varepsilon}\right]H_\tau.
 \label{ch08:ac:absorption-condition}
\end{align}
The coefficient of $F_\tau$ can be made positive exactly when
\begin{equation}\label{ch08:ac:ssy-alpha-strict}
 \alpha^2<K_0
 \quad\Longleftrightarrow\quad
 (\alpha-1)^2<\frac2n.
\end{equation}
Indeed, if \eqref{ch08:ac:ssy-alpha-strict} holds, choose $\varepsilon=(K_0-\alpha^2)/2$ and then $\delta>0$ so small that $(1+\delta)\alpha^2<K_0-\varepsilon$.  Both parameters are independent of $\tau$ and of the cutoff.  With these choices, \eqref{ch08:ac:absorption-condition} becomes
\begin{equation}\label{ch08:ac:ssy-uniform-tau}
 F_\tau\le C(n,\alpha)H_\tau.
\end{equation}

We now let $\tau\downarrow0$ with $0<\tau\le1$.  All integrands are supported in the compact support of $\eta$.  Since $0\le|\nabla u_\tau|\le|\nabla u|$ on $\{u>0\}$ and $\alpha\ge1$,
\begin{align}
 u^2u_\tau^{2\alpha}\eta^2
 &\le(u^2+1)^{\alpha+1}\eta^2,\label{ch08:ac:ssy-dominate-F}\\
 u_\tau^{2\alpha-2}|\nabla u_\tau|^2\eta^2
 &\le(u^2+1)^{\alpha-1}|\nabla u|^2\eta^2,\label{ch08:ac:ssy-dominate-E}\\
 u_\tau^{2\alpha}|\nabla\eta|^2
 &\le(u^2+1)^\alpha|\nabla\eta|^2.\label{ch08:ac:ssy-dominate-H}
\end{align}
The dominating functions are integrable on the compact support.  Pointwise convergence on $\{u>0\}$, together with $\nabla u_\tau=0$ on $\{u=0\}$, gives
\begin{equation}\label{ch08:ac:ssy-tau-limits}
 E_\tau\longrightarrow E,\qquad F_\tau\longrightarrow F,\qquad H_\tau\longrightarrow H,
\end{equation}
where $E,F,H$ are the corresponding unregularized integrals.  Therefore \eqref{ch08:ac:ssy-uniform-tau} passes to the limit:
\begin{equation}\label{ch08:ac:ssy-unregularized-alpha}
 \int u^{2\alpha+2}\eta^2
 \le C(n,\alpha)\int u^{2\alpha}|\nabla\eta|^2.
\end{equation}

Finally, put $p=\alpha+1$ and $\eta=\Psi^p$.  The parameter conditions in \eqref{ch08:ac:ssy-alpha-strict} become
\begin{equation}\label{ch08:ac:alpha-range}
 2\le p<2+\sqrt{\frac2n},
\end{equation}
while
\begin{equation}\label{ch08:ac:eta-gradient}
 |\nabla\eta|^2=p^2\Psi^{2p-2}|\nabla\Psi|^2.
\end{equation}
Substituting these identities into \eqref{ch08:ac:ssy-unregularized-alpha} proves \eqref{ch08:ac:ssy-cutoff-inequality}, including the zero set of $|A|$.
\end{proof}

\subsection{Double-Layer Error Decay}

\begin{lemma}\label{ch08:ac:double-layer-decay}
Assume the hypotheses of Proposition \ref{ch08:ac:curvature-decay}, and let $\Psi=\Psi_{R,\gamma}$ be the double-layer cutoff.  If $p>n/2$, then the right-hand side of \eqref{ch08:ac:ssy-cutoff-inequality} tends to zero as $R\to\infty$.  More precisely, its inner and outer parts satisfy
\begin{align}
 \mathcal H_{\mathrm{in}}(R)&\le C R^{n-2p},\label{ch08:ac:Hin-decay}\\
 \mathcal H_{\mathrm{out}}(R)&\le C\frac{R^{n-2p}}{L(R,\gamma)^2},
 \qquad L(R,\gamma)\asymp\log R.\label{ch08:ac:Hout-decay}
\end{align}
\end{lemma}

\begin{proof}
The weighted counterpart of these cutoff errors is recorded in Corollary \ref{ch08:ac:curvature-cutoff-errors}; here we use the unweighted form required by Theorem \ref{ch08:ac:ssy-cutoff}.  Let $a=n-2p<0$.  Since $p>n/2\ge1$, we have $2p-2>0$.  Because $0\le\Psi\le1$ and $|\nabla_Md|\le1$, the powers $\Psi^{2p-2}$ and the radial projection can be bounded by one in both error terms.  We estimate the inner and outer supports separately.

On $R<d<2R$, the exact gradient formula gives $|\nabla\Psi|^2=(4R^2)^{-1}$.  Moreover, $|A|\le C_A(1+d)^{-1}\le C_Ad^{-1}$.  Therefore
\begin{align}
 \mathcal H_{\mathrm{in}}(R)
 &=\int_{R<d<2R}|A|^{2p-2}\Psi^{2p-2}
 |\nabla\Psi|^2\,d\mu\notag\\
 &\le\frac{C_A^{2p-2}}{4R^2}
 \int_{R<d<2R}d^{-(2p-2)}\,d\mu\notag\\
 &\le\frac{C_A^{2p-2}}4R^{-2p}\mu(B_{2R}(o))\notag\\
 &\le C_A^{2p-2}2^{n-2}\Lambda R^{n-2p}.
 \label{ch08:ac:Hin-computation}
\end{align}
The last line uses $\mu(B_{2R}(o))\le2^n\Lambda R^n$.  This proves \eqref{ch08:ac:Hin-decay} with an explicit dependence on the curvature and volume constants.

On the outer annulus, the logarithmic branch gives
\begin{equation}\label{ch08:ac:outer-gradient-again}
 |\nabla\Psi|^2=\frac1{4d^2L^2}.
\end{equation}
After bounding $\Psi^{2p-2}$ and $|\nabla_Md|^2$ by one, we obtain
\begin{align}
 \mathcal H_{\mathrm{out}}(R)
 &\le\frac{C_A^{2p-2}}{4L^2}
 \int_{2R<d<R^\gamma}d^{-(2p-2)}d^{-2}\,d\mu\notag\\
 &\le\frac{C_A^{2p-2}}{4L^2}
 \int_{d>2R}d^{-2p}\,d\mu.
 \label{ch08:ac:Hout-integral}
\end{align}
For $k\ge1$, put $B_k=\{2^kR<d\le2^{k+1}R\}$.  On $B_k$, $d^{-2p}\le(2^kR)^{-2p}$, while
\begin{equation}\label{ch08:ac:Hout-Bk-mass}
 \mu(B_k)\le\mu(B_{2^{k+1}R}(o))
 \le2^n\Lambda(2^kR)^n.
\end{equation}
Consequently,
\begin{align}
 \int_{d>2R}d^{-2p}\,d\mu
 &\le2^n\Lambda R^{n-2p}\sum_{k=1}^{\infty}2^{(n-2p)k}\notag\\
 &=2^n\Lambda R^a\frac{2^a}{1-2^a},
 \label{ch08:ac:Hout-dyadic}
\end{align}
where the geometric series converges because $a<0$.  Combining \eqref{ch08:ac:Hout-integral} and \eqref{ch08:ac:Hout-dyadic} gives
\begin{equation}\label{ch08:ac:Hout-explicit-constant}
 \mathcal H_{\mathrm{out}}(R)
 \le C_A^{2p-2}2^{n-2}\Lambda
 \frac{2^a}{1-2^a}\frac{R^{n-2p}}{L^2}.
\end{equation}
For fixed $\gamma>1$,
\begin{equation}\label{ch08:ac:Hout-log-asymptotic}
 L=(\gamma-1)\log R-\log2\asymp\log R,
\end{equation}
so \eqref{ch08:ac:Hout-decay} follows.  Finally,
\begin{equation}\label{ch08:ac:double-error-total-limit}
 \mathcal H_{\mathrm{in}}(R)+\mathcal H_{\mathrm{out}}(R)
 \le C R^{n-2p}(1+L^{-2})\longrightarrow0
\end{equation}
because $n-2p<0$.  Multiplication by the constant $C(n,p)$ in Theorem \ref{ch08:ac:ssy-cutoff} preserves the limit.
\end{proof}

\subsection{Direct Rigidity in Dimensions Three through Five}

\begin{theorem}\label{ch08:ac:cutoff-rigidity-low}
Let $M^n\to\chHR^{n+1}$ be a complete connected properly immersed two-sided stable minimal hypersurface with $3\le n\le5$ and Euclidean volume growth.  Then $M$ is an affine hyperplane.
\end{theorem}

\begin{proof}
The proof separates the exponent choice, the two cutoff errors, and the limiting argument.  We need a parameter satisfying both
\begin{equation}\label{ch08:ac:lowrigidity-p-two-conditions}
 2\le p<2+\sqrt{\frac2n}
 \quad\text{and}\quad p>\frac n2.
\end{equation}
The first condition permits the absorption in Theorem \ref{ch08:ac:ssy-cutoff}; the second makes the annular series in Lemma \ref{ch08:ac:double-layer-decay} converge.  Such a parameter exists precisely when
\begin{equation}\label{ch08:ac:p-existence}
 \max\left\{2,\frac n2\right\}<2+\sqrt{\frac2n}.
\end{equation}
For $n=3,4,5$, we may make the following explicit choices:
\begin{align}
 n=3:&\qquad p=2,
 &2<2+\sqrt{\frac23},\qquad 2>\frac32,
 \label{ch08:ac:p-choice-n3}\\
 n=4:&\qquad p=\frac94,
 &\frac94-2=\frac14,\qquad \frac1{16}<\frac12,\qquad \frac94>2,
 \label{ch08:ac:p-choice-n4}\\
 n=5:&\qquad p=\frac{64}{25},
 &\frac{64}{25}-2=\frac{14}{25},\qquad
 \frac{196}{625}<\frac25,\qquad \frac{64}{25}>\frac52.
 \label{ch08:ac:p-choice-n5}
\end{align}
Thus \eqref{ch08:ac:lowrigidity-p-two-conditions} holds in each case.  By contrast, at $n=6$ the required inequalities would imply
\begin{equation}\label{ch08:ac:p-choice-n6-empty}
 3<p<2+\sqrt{\frac13}<3,
\end{equation}
which is impossible.  This arithmetic, rather than an arbitrary dimensional restriction, is the reason the direct argument stops before dimension six.

Fix one of the explicit values in \eqref{ch08:ac:p-choice-n3}--\eqref{ch08:ac:p-choice-n5}, and fix $\gamma>1$.  For all sufficiently large $R$, Definition \ref{ch08:ac:double-layer-definition} applies.  Theorem \ref{ch08:ac:ssy-cutoff} and Lemma \ref{ch08:ac:double-layer-decay} give
\begin{align}
 0\le\int_M|A|^{2p}\Psi_{R,\gamma}^{2p}\,d\mu
 &\le C(n,p)\left(\mathcal H_{\mathrm{in}}(R)+
 \mathcal H_{\mathrm{out}}(R)\right)\notag\\
 &\le C(n,p,M)R^{n-2p}
 \left(1+\frac1{L(R,\gamma)^2}\right).
 \label{ch08:ac:lowrigidity-uniform-cutoff}
\end{align}
Since $n-2p<0$ and
\begin{equation}\label{ch08:ac:lowrigidity-L-limit}
 L(R,\gamma)=(\gamma-1)\log R-\log2\longrightarrow\infty,
\end{equation}
the right side of \eqref{ch08:ac:lowrigidity-uniform-cutoff} tends to zero.

For every fixed $x\in M$, $\Psi_{R,\gamma}(x)=1$ whenever $R\ge d(x)$.  Consequently,
\begin{equation}\label{ch08:ac:lowrigidity-pointwise-cutoff}
 \lim_{R\to\infty}|A|^{2p}(x)\Psi_{R,\gamma}(x)^{2p}
 =|A|^{2p}(x).
\end{equation}
Since monotone convergence is not available in $R$, Fatou's lemma yields
\begin{align}
 \int_M|A|^{2p}\,d\mu
 &\le\liminf_{R\to\infty}
 \int_M|A|^{2p}\Psi_{R,\gamma}^{2p}\,d\mu\notag\\
 &=0.
 \label{ch08:ac:curvature-Lp-zero}
\end{align}
Thus $A=0$ almost everywhere, and smoothness gives $A\equiv0$.  The shape operator and the derivative of the Gauss map therefore vanish identically:
\begin{equation}\label{ch08:ac:lowrigidity-gauss-constant}
 D_V\nu=-A(V)=0\qquad(V\in TM),
\end{equation}
where $\nu$ is a unit normal and $A(V)$ denotes the shape operator applied to $V$.  Connectedness makes $\nu$ constant, so $M$ is contained in an affine hyperplane $P=\{x:\langle x,\nu\rangle=c\}$.  A complete connected immersed totally geodesic hypersurface in $P$ is onto $P$ by the covering property of a local isometry, hence $M=P$.
\end{proof}

\subsection{Full Integer-Multiplicity Classification}

\begin{theorem}\label{ch08:ac:full-classification}
Let $3\le n\le6$ and $0<\delta<n/2$.  Let $V$ be a connected, two-sided stable stationary integral $n$-varifold in $\chHR^{n+1}$ with finite weighted density $\Theta_\delta(\|V\|,o)<\infty$.  Assume that $\spt\|V\|$ is closed in $\chHR^{n+1}$ and that $V$ satisfies the $\alpha$-Structural Hypothesis for some $\alpha\in(0,1/2)$, equivalently that its singular set is $\mathcal H^{n-1}$-null in the stable-varifold sense.  Then there exist an affine hyperplane $P$ and a positive integer $m$ such that
\begin{equation}\label{ch08:ac:classification-conclusion}
 V=v(P,m).
\end{equation}
If the multiplicity is normalized to one, this reduces to $V=v(P,1)$.
\end{theorem}

\begin{proof}
We proceed from measure-theoretic regularity to the smooth curvature argument and then recover the multiplicity.  Put $\mu=\|V\|$ and $\Theta=\Theta_\delta(\mu,o)$.  Since $n\le6$ and $V$ satisfies the $\alpha$-Structural Hypothesis, Theorem \ref{ch08:ac:weighted-Allard} gives
\begin{equation}\label{ch08:ac:classification-regularity}
 \sing V=\varnothing,\qquad V=v(M,m),
\end{equation}
where $M=\spt\mu$ is a smooth embedded minimal hypersurface and $m$ is a positive integer constant on each connected component.  Connectedness of $V$ gives one component and hence one integer $m$.  In particular,
\begin{equation}\label{ch08:ac:classification-weight-measures}
 \mu=m\HH^n\llcorner M.
\end{equation}

The finite weighted density supplies the volume-growth input without assuming multiplicity one.  By Theorem \ref{ch08:ac:density-equivalence},
\begin{equation}\label{ch08:ac:classification-mass-mu}
 \mu(B_R(o))\le2^\delta\Theta R^n\qquad(R>0).
\end{equation}
Dividing by $m$ and using \eqref{ch08:ac:classification-weight-measures}, we obtain
\begin{equation}\label{ch08:ac:classification-mass-M}
 \HH^n(M\cap B_R(o))\le\Lambda_M R^n,
 \qquad \Lambda_M=\frac{2^\delta\Theta}{m}<\infty.
\end{equation}
Thus finite weighted density is converted into precisely the all-scale Euclidean volume growth required by the smooth curvature estimates.

The support $M$ is closed in $\chHR^{n+1}$ by hypothesis.  Its inclusion is therefore a proper embedding: if $K\subset\chHR^{n+1}$ is compact, then $M\cap K$ is closed and bounded, hence compact.  Consequently,
\begin{equation}\label{ch08:ac:classification-properness}
 M\cap K\ \text{is compact for every compact }K\subset\chHR^{n+1}.
\end{equation}
This provides the properness and completeness needed in the smooth theorems.  Two-sidedness of $V$ gives a global unit normal on $M$.

Stability also passes to the underlying multiplicity-one hypersurface without changing its form.  For every $\varphi\in C_c^\infty(M)$,
\begin{align}
 0\le Q_V(\varphi,\varphi)
 &=\int_M(|\nabla\varphi|^2-|A|^2\varphi^2)\,d\mu\notag\\
 &=m\int_M(|\nabla\varphi|^2-|A|^2\varphi^2)\,d\HH^n
 =mQ_M(\varphi,\varphi).
 \label{ch08:ac:classification-stability}
\end{align}
Dividing by $m$ gives $Q_M(\varphi,\varphi)\ge0$, so $M$ satisfies the smooth stability inequality.

If $3\le n\le5$, Theorem \ref{ch08:ac:cutoff-rigidity-low} applies to $M$ and combines the interior curvature estimate, the stability--Simons inequality, and the double-layer cutoff.  Therefore
\begin{equation}\label{ch08:ac:classification-low-flat}
 A_M\equiv0\qquad(3\le n\le5).
\end{equation}
If $n=6$, we instead use Bellettini's Theorem 1 \cite{ch10:Bellettini2025}.  The mass hypothesis is \eqref{ch08:ac:classification-mass-M}, while properness, two-sidedness, and stability have been verified in \eqref{ch08:ac:classification-properness} and \eqref{ch08:ac:classification-stability}.  Its conclusion is that $M$ is a union of affine hyperplanes.  Connectedness and embeddedness reduce that union to one hyperplane:
\begin{equation}\label{ch08:ac:classification-six-flat}
 M=P\quad\text{for an affine hyperplane }P\qquad(n=6).
\end{equation}
In the low-dimensional case, the same conclusion follows from \eqref{ch08:ac:classification-low-flat} and connectedness.  Combining both dimensional cases with \eqref{ch08:ac:classification-regularity} gives
\begin{equation}\label{ch08:ac:classification-final-representation}
 V=v(M,m)=v(P,m),\qquad m\in\mathbb Z_{>0}.
\end{equation}
The integer $m$ is retained throughout the argument.  Under the additional normalization $m=1$, \eqref{ch08:ac:classification-final-representation} becomes $V=v(P,1)$.
\end{proof}

\begin{remark}
For $3\le n\le5$, the flatness conclusion in Theorem \ref{ch08:ac:full-classification} comes from the double-layer cutoff proof in Theorem \ref{ch08:ac:cutoff-rigidity-low}.  The six-dimensional endpoint uses Bellettini's volume-growth Bernstein theorem as an external classification input.
\end{remark}

\subsection{The Seven-Dimensional Simons-Cone Obstruction}\label{ch08:ac:dimensional-sharpness}

\begin{theorem}\label{ch08:thm:Simons-obstruction}
The Simons cone
\begin{equation}\label{ch08:eq:Simons-cone-author}
 C_S=\{(x,y)\in\chHR^4\times\chHR^4:|x|^2=|y|^2\}
\end{equation}
is a connected two-sided stable minimal hypercone with isolated vertex singularity \cite[Theorem~6.1.2]{ch08:Simons1968}.  Its Clifford link has area $\pi^4/2$, and the cone satisfies
\begin{equation}\label{ch08:eq:Simons-volume-author}
 \HH^7(C_S\cap B_R)=\frac{\pi^4}{14}R^7.
\end{equation}
The exact cone-density formula therefore gives
\begin{equation}\label{ch08:eq:Simons-direct-integral}
 \int_{B_R}w_\delta\,d\HH^7
 =\frac{\pi^4}{2}\int_0^R(1+r^2)^{-\delta}r^6\,dr.
\end{equation}
Consequently,
\begin{equation}\label{ch08:eq:Simons-density-author}
 \Theta_\delta(\HH^7\llcorner C_S,0)=\frac{\pi^4}{2(7-2\delta)},
 \qquad0<\delta<7/2.
\end{equation}
It satisfies the structural hypothesis, so the full classification cannot be extended to $n=7$.
\end{theorem}

\begin{proof}
We first compute the link geometry and the cone volume.  Let
\begin{equation}\label{ch08:eq:Clifford-link}
 \Sigma=S^3(a)\times S^3(b)\subset S^7,
 \qquad a=b=1/\sqrt2.
\end{equation}
More generally, for $S^p(a)\times S^q(b)\subset S^{p+q+1}$ with $a^2+b^2=1$, the principal curvatures of the link are, up to the sign convention for the normal,
\begin{equation}\label{ch08:eq:Clifford-principal}
 -\frac{b}{a}\quad\text{with multiplicity }p,
 \qquad
 \frac{a}{b}\quad\text{with multiplicity }q.
\end{equation}
The link is minimal exactly when
\begin{equation}\label{ch08:eq:Clifford-minimal-condition}
 -p\frac{b}{a}+q\frac{a}{b}=0,
\end{equation}
which, together with $a^2+b^2=1$, gives $a^2=p/(p+q)$ and $b^2=q/(p+q)$.  For $p=q=3$, this yields $a=b=1/\sqrt2$ and principal curvatures $-1$ and $1$, each with multiplicity three.  Hence the link in \eqref{ch08:eq:Clifford-link} is minimal.

The cone away from the vertex is parametrized by
\begin{equation}\label{ch08:eq:cone-parametrization}
 F(r,\sigma)=r\sigma,
 \qquad r>0,\quad\sigma\in\Sigma.
\end{equation}
Its induced metric and volume element are
\begin{align}
 F^*g_{\chHR^8}&=dr^2+r^2g_\Sigma,\label{ch08:eq:cone-metric}\\
 \chHdd\HH^7&=r^6\chHdd r\,\chHdd\HH^6(\sigma).\label{ch08:eq:cone-volume-element}
\end{align}
A minimal link in the unit sphere gives a minimal cone in the ambient Euclidean space.  Simons' Theorem 6.1.2 proves stability of this seven-dimensional cone by the second-variation analysis of its truncated cones \cite{ch08:Simons1968}.  The minimality calculation above supplies only the first-order geometric input.

The area of the link can be computed explicitly.  Since $\HH^3(S^3(\rho))=2\pi^2\rho^3$,
\begin{equation}\label{ch08:eq:Clifford-link-area}
 c_\Sigma:=\HH^6(\Sigma)
 =(2\pi^2a^3)(2\pi^2b^3)
 =4\pi^4(1/\sqrt2)^6
 =\frac{\pi^4}{2}.
\end{equation}
Integration of \eqref{ch08:eq:cone-volume-element} therefore gives
\begin{equation}\label{ch08:eq:Simons-exact-volume}
 \HH^7(C_S\cap B_R)
 =c_\Sigma\int_0^Rr^6\chHdd r
 =\frac{\pi^4}{14}R^7.
\end{equation}
This identifies the homogeneous-volume constant in \eqref{ch08:eq:Simons-volume-author} as $c_C=\pi^4/14$, with link area $c_\Sigma=\pi^4/2$, and also yields Euclidean volume growth.

At a point $F(r,\sigma)$, a unit normal to the link extends constantly in $r$ to a unit normal of the cone.  It is orthogonal to the radial direction $\partial_rF=\sigma$ and to every tangent vector $r\,\partial_{v}F$ for $v\in T_\sigma\Sigma$.  Thus the regular part is two-sided.  The support is connected, and the only non-smooth point is $r=0$.  In particular, $\HH^6(\sing C_S)=0$, which verifies the structural hypothesis through the criterion in \cite{ch10:Wick2014}.

Next, substituting \eqref{ch08:eq:Clifford-link-area} into \eqref{ch08:eq:Simons-direct-integral} gives
\begin{equation}\label{ch08:eq:Simons-weighted-exact}
 \int_{B_R}w_\delta\chHdd\HH^7
 =\frac{\pi^4}{2}\int_0^R(1+r^2)^{-\delta}r^6\chHdd r.
\end{equation}
For $0<\delta<7/2$, the normalized outer density therefore converges to
\begin{equation}\label{ch08:eq:Simons-weighted-limit-exact}
 \frac{\pi^4}{2(7-2\delta)}.
\end{equation}

We now derive \eqref{ch08:eq:Clifford-principal} rather than merely quoting it.  Consider
\begin{equation}\label{ch08:eq:general-Clifford}
 \Sigma_{a,b}=S^p(a)\times S^q(b)
 =\{(x,y):|x|=a,\ |y|=b\},
 \qquad a^2+b^2=1,
\end{equation}
as a hypersurface of the unit sphere $S^{p+q+1}$.  Its dimension is $p+q$.

At $(x,y)$, tangent vectors are pairs $(u,v)$ satisfying
\begin{equation}\label{ch08:eq:Clifford-tangent}
 x\cdot u=0,\qquad y\cdot v=0.
\end{equation}
A unit normal in the sphere is
\begin{equation}\label{ch08:eq:Clifford-normal}
 \nu(x,y)=\left(\frac{b}{a}x,-\frac{a}{b}y\right).
\end{equation}
Indeed, its squared norm is
\begin{equation}\label{ch08:eq:Clifford-normal-norm}
 \frac{b^2}{a^2}a^2+\frac{a^2}{b^2}b^2=a^2+b^2=1,
\end{equation}
and it is orthogonal both to the radial vector $(x,y)$ and to every tangent vector satisfying \eqref{ch08:eq:Clifford-tangent}.

For a tangent variation $(u,0)$, differentiation of \eqref{ch08:eq:Clifford-normal} gives
\begin{equation}\label{ch08:eq:Clifford-shape-u}
 D_{(u,0)}\nu=\left(\frac{b}{a}u,0\right).
\end{equation}
For a variation $(0,v)$,
\begin{equation}\label{ch08:eq:Clifford-shape-v}
 D_{(0,v)}\nu=\left(0,-\frac{a}{b}v\right).
\end{equation}
Thus, with the sign convention $\nu\mapsto-\nu$ if necessary, the principal curvatures are $-b/a$ with multiplicity $p$ and $a/b$ with multiplicity $q$.  The mean curvature is therefore
\begin{equation}\label{ch08:eq:Clifford-mean-curvature}
 H=-p\frac{b}{a}+q\frac{a}{b}
 =\frac{-pb^2+qa^2}{ab}.
\end{equation}
It vanishes exactly when $pb^2=qa^2$.  Combining this with $a^2+b^2=1$ yields
\begin{equation}\label{ch08:eq:Clifford-radii-derived}
 a^2=\frac{p}{p+q},\qquad b^2=\frac{q}{p+q}.
\end{equation}
When $p=q=3$, both radii equal $1/\sqrt2$, and the principal curvatures are $-1$ and $1$ with multiplicity three each.  This completes the minimality calculation for the link.

The normal of the cone $F(r,\sigma)=r\sigma$ can be taken to be $\nu(\sigma)$, independent of $r$.  Its derivative along $\partial_rF$ is zero, and it remains orthogonal to all link tangent directions.  Hence the cone is minimal away from the vertex whenever the link is minimal in the sphere.  Stability, however, is a second-variation property and is not decided by this first-order calculation.

All geometric hypotheses in the obstruction theorem have now been checked independently of the general rigidity proof.
\end{proof}

\begin{example}\label{ch08:ex:Simons-delta3}
For the Simons cone with $\delta=3$, \eqref{ch08:eq:Simons-weighted-limit-exact} gives
\begin{equation}\label{ch08:eq:Simons-delta3-example}
 \lim_{R\to\infty}R^{-(7-6)}\int_{B_R}w_3\chHdd\HH^7
 =\frac{\pi^4}{2}.
\end{equation}
The unweighted volume remains $\pi^4R^7/14$, so the weighted and unweighted growth exponents are distinct.
\end{example}

\section{Finite Index and Singular Sets}\label{ch08:section:applications-extensions}

\subsection{Finite-Index Structure}

For $n=3,4$, an end is regular at infinity if it is a graph with
\begin{equation}\label{ch08:eq:regular-end}
 w(x)=b+a|x|^{2-n}+\sum_{j=1}^nc_jx_j|x|^{-n}+O(|x|^{-n}).
\end{equation}
This is an asymptotic condition, not exact flatness.

\begin{remark}\label{ch08:ac:finite-index-restored}
For a complete connected two-sided minimal immersion $M^n\to\chHR^{n+1}$ with finite Morse index:
\begin{enumerate}
 \item if $n=3$, then $M$ has finitely many ends, each regular at infinity, and cubic volume growth \cite[Corollary~7]{ch10:ChodoshLi2024};
 \item if $n=4$, finite index is equivalent to finite total curvature, and $M$ is proper, has finitely many regular-at-infinity ends, and has Euclidean volume growth \cite[Theorem~1.4]{ch10:ChodoshLiMinterStryker2024}.
\end{enumerate}
\end{remark}

\subsection{Catenoid Geometry and Regular Ends}

\begin{proposition}\label{ch08:prop:catenoid-geometry}
For $n\ge3$, the rotationally symmetric hypersurface parametrized by $F(s,\omega)=(\varphi(s)\omega,s)$, $\omega\in S^{n-1}$, with neck radius $\varphi_0$, satisfies the catenoid equation $\varphi\varphi''=(n-1)(1+\varphi'^2)$ and the first integral
\[
 1+\varphi'^2=\varphi_0^{-2(n-1)}\varphi^{2(n-1)}.
\]
Its curvature is
\begin{equation}\label{ch08:eq:catenoid-curvature}
 |A|^2=n(n-1)\varphi_0^{2(n-1)}\varphi^{-2n}>0,
\end{equation}
and its area has Euclidean growth.  Each end has finite height and is asymptotic to a hyperplane.  More precisely, with $a=\varphi_0^{-2(n-1)}$ and $C_1=a^{-1/2}/(n-2)$, its graph height satisfies
\[
 s(r)=S-C_1r^{2-n}+O(r^{4-3n}).
\]
For $n=3,4$, the remainder is $O(r^{-n})$, so each end has the regular-at-infinity form \eqref{ch08:eq:regular-end}, but the hypersurface is not exactly flat outside any compact set.
\end{proposition}

\begin{proof}
We use the rotationally symmetric parametrization
\begin{equation}\label{ch08:eq:catenoid-param}
 F(s,\omega)=(\varphi(s)\omega,s),\qquad \omega\in S^{n-1}.
\end{equation}
The induced metric is
\begin{equation}\label{ch08:eq:catenoid-metric}
 g=(1+\varphi'^2)ds^2+\varphi^2g_{S^{n-1}}.
\end{equation}
The principal curvatures, with a consistent choice of normal, are
\begin{equation}\label{ch08:eq:catenoid-principal}
 k_s=-\frac{\varphi''}{(1+\varphi'^2)^{3/2}},
 \qquad
 k_\omega=\frac1{\varphi(1+\varphi'^2)^{1/2}},
\end{equation}
where $k_\omega$ has multiplicity $n-1$.  Minimality means $k_s+(n-1)k_\omega=0$, hence
\begin{equation}\label{ch08:eq:catenoid-ODE-derived}
 \frac{\varphi''}{(1+\varphi'^2)^{3/2}}
 =\frac{n-1}{\varphi(1+\varphi'^2)^{1/2}},
\end{equation}
or equivalently $\varphi\varphi''=(n-1)(1+\varphi'^2)$.

Set $m=n-1$ and consider
\begin{equation}\label{ch08:eq:catenoid-first-integral}
 (1+\varphi'^2)\varphi^{-2m}=a.
\end{equation}
Differentiation of the left-hand side gives
\begin{align}
 \frac{d}{ds}\left[(1+\varphi'^2)\varphi^{-2m}\right]
 &=2\varphi'\varphi^{-2m-1}
 \left[\varphi\varphi''-m(1+\varphi'^2)\right]=0.
 \label{ch08:eq:first-integral-derivative}
\end{align}
Thus $a$ is constant.  At the neck, $\varphi(0)=\varphi_0$ and $\varphi'(0)=0$, so
\begin{equation}\label{ch08:eq:catenoid-a-value}
 a=\varphi_0^{-2(n-1)}.
\end{equation}
Consequently,
\begin{equation}\label{ch08:eq:catenoid-first-integral-explicit}
 1+\varphi'^2=a\varphi^{2(n-1)},
 \qquad
 \frac{ds}{d\varphi}=(a\varphi^{2(n-1)}-1)^{-1/2}.
\end{equation}

As $\varphi\to\infty$,
\begin{equation}\label{ch08:eq:catenoid-height-asymptotic}
 \frac{ds}{d\varphi}\sim a^{-1/2}\varphi^{-(n-1)}.
\end{equation}
For $n\ge3$, $n-1>1$, so this is integrable at infinity.  The total height
\begin{equation}\label{ch08:eq:catenoid-finite-height}
 S-S_0\asymp\int^\infty\varphi^{-(n-1)}\chHdd\varphi
\end{equation}
is therefore finite.  For $n=2$, the integral is logarithmically divergent, which explains the different classical catenoid height behavior.

Using minimality to relate $k_s$ and $k_\omega$, we obtain
\begin{align}
 |A|^2
 &=k_s^2+(n-1)k_\omega^2
 =n(n-1)k_\omega^2\notag\\
 &=\frac{n(n-1)}{\varphi^2(1+\varphi'^2)}.
 \label{ch08:eq:catenoid-curvature-step}
\end{align}
Substituting \eqref{ch08:eq:catenoid-first-integral-explicit} and \eqref{ch08:eq:catenoid-a-value} gives
\begin{equation}\label{ch08:eq:catenoid-curvature-derived}
 |A|^2=n(n-1)a^{-1}\varphi^{-2n}
 =n(n-1)\varphi_0^{2(n-1)}\varphi^{-2n}.
\end{equation}
This is exactly \eqref{ch08:eq:catenoid-curvature}, and it is strictly positive for every finite $\varphi$.

The volume element from \eqref{ch08:eq:catenoid-metric} is
\begin{equation}\label{ch08:eq:catenoid-volume-derived}
 \chHdd\mu=\varphi^{n-1}\sqrt{1+\varphi'^2}\chHdd s\,\chHdd S(\omega).
\end{equation}
Changing the radial parameter from $s$ to $\varphi$ and using the first integral,
\begin{align}
 \varphi^{n-1}\sqrt{1+\varphi'^2}\frac{ds}{d\varphi}
 &=\sqrt a\,\varphi^{2n-2}(a\varphi^{2(n-1)}-1)^{-1/2}\notag\\
 &\sim\varphi^{n-1}.
 \label{ch08:eq:catenoid-area-radial}
\end{align}
Hence the area up to radial height $\varphi=R$ grows like a constant times $R^n$.  Since an ambient Euclidean ball $B_R$ restricts $\varphi$ to at most $R$, this gives the required Euclidean upper area growth.  The computation is independent of the finite-index theorem and verifies the Euclidean volume-growth hypothesis used in the weighted-density equivalence.

We next derive the graph equation and verify compatibility with the regular-end asymptotics.

For a smooth function $u$ on a domain $\Omega\subset\chHR^n$, the area of its graph is
\begin{equation}\label{ch08:eq:graph-area}
 \mathcal A(u)=\int_\Omega\sqrt{1+|\nabla u|^2}\chHdd x.
\end{equation}
For a compactly supported variation $\varphi$,
\begin{align}
 \left.\frac{d}{dt}\mathcal A(u+t\varphi)\right|_{t=0}
 &=\int_\Omega\frac{\nabla u\cdot\nabla\varphi}{\sqrt{1+|\nabla u|^2}}\chHdd x\notag\\
 &=-\int_\Omega\operatorname{div}
 \left(\frac{\nabla u}{\sqrt{1+|\nabla u|^2}}\right)\varphi\chHdd x.
 \label{ch08:eq:graph-first-variation}
\end{align}
Thus a minimal graph satisfies
\begin{equation}\label{ch08:eq:minimal-graph-equation}
 \operatorname{div}\left(\frac{\nabla u}{\sqrt{1+|\nabla u|^2}}\right)=0.
\end{equation}
For a plane, $u$ is affine and the equation holds identically.  The second variation at a plane is
\begin{equation}\label{ch08:eq:graph-plane-second-variation}
 \left.\frac{d^2}{dt^2}\mathcal A(t\varphi)\right|_{t=0}
 =\int|\nabla\varphi|^2\chHdd x\ge0,
\end{equation}
which agrees with Proposition \ref{ch08:prop:second-variation}.

For a nearly planar graph with $|\nabla u|$ small, the principal linear part of \eqref{ch08:eq:minimal-graph-equation} is $\Delta u=0$.  The leading terms in \eqref{ch08:eq:regular-end} are consistent with this linearization: $|x|^{2-n}$ is harmonic away from the origin for $n\ge3$, and $x_j|x|^{-n}$ is a constant multiple of its derivative $\partial_j|x|^{2-n}$.

For the higher-dimensional catenoid, the first integral $1+\varphi'^2=a\varphi^{2(n-1)}$.  Expanding its square root yields more than the leading asymptotic:
\begin{align}
 \frac{ds}{d\varphi}
 &=a^{-1/2}\varphi^{-(n-1)}
 \left(1-a^{-1}\varphi^{-2(n-1)}\right)^{-1/2}\notag\\
 &=a^{-1/2}\varphi^{1-n}
 +\frac12a^{-3/2}\varphi^{3-3n}
 +O(\varphi^{5-5n}).
 \label{ch08:eq:catenoid-graph-derivative}
\end{align}
Since the height $s$ approaches a finite limit $S$ for $n\ge3$, integration from $\varphi$ to infinity gives
\begin{align}
 S-s(\varphi)
 &=C_1\varphi^{2-n}+C_2\varphi^{4-3n}
 +O(\varphi^{6-5n}),
 \label{ch08:eq:catenoid-graph-height}\\
 C_1&=\frac{a^{-1/2}}{n-2},\qquad
 C_2=\frac{a^{-3/2}}{2(3n-4)}.
 \label{ch08:eq:catenoid-graph-constants}
\end{align}
Writing $r=\varphi$ for the radial coordinate on the asymptotic hyperplane, the end therefore has graph height
\begin{equation}\label{ch08:eq:catenoid-regular-end-verified}
 s(r)=S-C_1r^{2-n}+O(r^{4-3n}).
\end{equation}
For $n=3,4$, $4-3n<-n$, so the remainder is $O(r^{-n})$.  Thus \eqref{ch08:eq:catenoid-regular-end-verified} has exactly the regular-end form \eqref{ch08:eq:regular-end}: $b=S$, the coefficient of $r^{2-n}$ is $-C_1$, all dipole coefficients $c_j$ vanish, and the remainder has the required order.  The opposite end gives the reflected formula.  The slope $ds/dr$ tends to zero, so these large-$\varphi$ pieces are indeed graphs over exterior regions of their asymptotic hyperplanes.

This calculation distinguishes three notions:
\begin{enumerate}
 \item the end is asymptotic to a hyperplane;
 \item the end is a graph with regular-at-infinity asymptotics;
 \item the end is exactly a hyperplane outside a compact set.
\end{enumerate}
For $n=3,4$, the catenoid satisfies the first two but not the third, because \eqref{ch08:eq:catenoid-curvature-derived} shows that its curvature is nowhere zero.  The regular-end statement in Remark \ref{ch08:ac:finite-index-restored} is therefore both natural and sharp for these examples.
\end{proof}

\begin{remark}
The higher-dimensional catenoid has index one \cite{ch08:TamZhou2009}.  Its ends therefore distinguish regular-at-infinity asymptotics from exact flatness outside a compact set without invoking the finite-index structure theorems for this computation.
\end{remark}

\subsection{Aiex--McCurdy--Minter Singular-Set Estimates}

\begin{theorem}\label{ch08:ac:Aiex-singular}
Let $n\ge8$ and let $V$ be a stationary integral $n$-varifold in $B_2(0)\subset\chHR^{n+1}$ such that
\begin{equation}\label{ch08:ac:Aiex-hypotheses}
 \|V\|(B_2)\le\Lambda,\qquad
 \operatorname{index}(\reg V)<\infty,\qquad
 \mathcal H^{n-1}(\sing V)=0.
\end{equation}
Then $\sing V$ is countably $(n-7)$-rectifiable and, for $0<r\le1/2$,
\begin{align}
 \mathcal H^{n+1}(B_{r/8}(\sing V)\cap B_{1/2})
 &\le C_0(1+\operatorname{index}(\reg V))r^8,\label{ch08:ac:Aiex-tubular}\\
 \|V\|(B_{r/8}(\sing V)\cap B_{1/2})
 &\le C_0(1+\operatorname{index}(\reg V))r^7,\label{ch08:ac:Aiex-mass-tubular}
\end{align}
with $C_0=C_0(n,\Lambda)$.  In particular,
\begin{equation}\label{ch08:ac:Aiex-critical-measure}
 \mathcal H^{n-7}(\sing V\cap B_{1/2})
 \le C_0(1+\operatorname{index}(\reg V)).
\end{equation}
\end{theorem}
\begin{remark}
The rectifiability and quantitative estimates are Theorem A of Aiex--McCurdy--Minter \cite{ch08:AiexMcCurdyMinter2024}.
\end{remark}

\subsection{Local Weighted Singular-Set Bound}

\begin{corollary}\label{ch08:ac:weighted-singular-local}
Under the hypotheses of Theorem \ref{ch08:ac:Aiex-singular},
\begin{equation}\label{ch08:ac:weighted-singular-local-inequality}
 \int_{\sing V\cap B_{1/2}}w_\delta\,d\mathcal H^{n-7}
 \le C_0(1+\operatorname{index}(\reg V)).
\end{equation}
\end{corollary}

\begin{proof}
Since $w_\delta\le1$, \eqref{ch08:ac:weighted-singular-local-inequality} follows directly from \eqref{ch08:ac:Aiex-critical-measure}.
\end{proof}
\begin{remark}
Extending this local weighted bound to a global estimate requires control of the local constants under covering and convergence of the resulting weighted series.
\end{remark}

\subsection{Song's Closed-Ambient Estimate}

\begin{theorem}\label{ch08:ac:Song-singular}
Let $(N^{n+1},g)$ be a closed Riemannian manifold with $n\ge7$.  For every area bound $A>0$, there is $C_A=C_A(N,g,A)$ such that every closed embedded minimal hypersurface $\Sigma$ of area at most $A$ and smooth outside a singular set of dimension at most $n-7$ satisfies
\begin{equation}\label{ch08:ac:Song-bound}
 \mathcal H^{n-7}(\sing\Sigma)
 \le C_A(1+\operatorname{index}(\Sigma))^{7/n}.
\end{equation}
\end{theorem}
\begin{remark}
This estimate is Theorem 2 of Song \cite{ch08:Song2023}; its closed ambient setting and index exponent $7/n$ differ from those in the Aiex--McCurdy--Minter estimate recalled in Theorem \ref{ch08:ac:Aiex-singular}.
\end{remark}

\subsection{Boundary of the Method}

The direct double-layer cutoff rigidity argument currently covers $3\le n\le5$ because one can choose $n/2<p<2+\sqrt{2/n}$.  At $n=6$, this interval is empty and the external volume-growth Bernstein theorem is used.  A genuinely unified cutoff proof through dimension six would therefore require a new weighted absorption or iteration inequality.

Likewise, the local quantitative singular-set estimates do not automatically imply a global weighted $\mathcal H^{n-7}$-measure bound.  Such a conclusion requires control of the constants in a covering and convergence of the resulting weighted series.  A global estimate therefore requires a separate covering argument with uniform constants.

\section{Scaling and Blow-down Geometry}\label{ch08:section:scaling-blowdown}

\subsection{Scaling of Mass and Weights}\label{ch08:ac:scaling-subsection}

For $R>0$, define the dilation and dilated varifold by
\begin{equation}\label{ch08:ac:dilation-definition}
 \eta_R(x)=R^{-1}(x-o),\qquad V_R=(\eta_R)_\#V,
 \qquad \mu_R=\|V_R\|.
\end{equation}
The varifold pushforward already contains the $n$-dimensional Jacobian $J_n\eta_R=R^{-n}$ \cite[Chapter~8, (2.1)]{ch08:SimonGMT2014}; no additional scalar factor $R^{-n}$ is inserted.  Consequently, for every fixed $\rho>0$, the mass scales according to
\begin{equation}\label{ch08:ac:dilation-mass}
 \mu_R(B_\rho(0))=R^{-n}\mu(B_{R\rho}(o)).
\end{equation}
If $\mu(B_r(o))\le\Lambda r^n$, then
\begin{equation}\label{ch08:ac:dilation-uniform-mass}
 \mu_R(B_\rho(0))\le\Lambda\rho^n,
\end{equation}
so one volume-growth constant works at every scale.  This is the mass input for local blow-up and blow-down compactness.

The weight itself is not scale invariant.  Indeed,
\begin{equation}\label{ch08:ac:weight-scaling}
 w_\delta(o+Ry)=(1+R^2|y|^2)^{-\delta},
\end{equation}
and consequently, for fixed $y\ne0$,
\begin{equation}\label{ch08:ac:weight-scaling-limits}
 w_\delta(o+Ry)\sim R^{-2\delta}|y|^{-2\delta}\quad(R\to\infty),
 \qquad w_\delta(o+Ry)\to1\quad(R\to0).
\end{equation}
The two limits exhibit different normalizations.  A weighted first-variation identity consequently retains the explicit correction computed in Proposition \ref{ch08:ac:weighted-first-variation}.

\subsection{Classical Monotonicity}

\begin{theorem}\label{ch08:thm:classical-monotonicity}
Let $V$ be a stationary integral $n$-varifold, $y=x-o$, and $\mu=\|V\|$, and write $\mu(\rho)=\|V\|(B_\rho(o))$.  For $0<s<r$,
\begin{equation}\label{ch08:ac4:monotonicity-integrated}
 r^{-n}\mu(r)-s^{-n}\mu(s)
 =\int_{B_r(o)\setminus B_s(o)}
 \frac{|y^\perp|^2}{|y|^{n+2}}\,dV(x,S).
\end{equation}
Thus $\rho^{-n}\mu(\rho)$ is nondecreasing.  Equality for all scales implies radial tangency $V$-almost everywhere and conicity about $o$.  If $\mu(B_R(o))\le\Lambda R^n$, then
\begin{equation}\label{ch08:ac4:density-infinity}
 D_\infty:=\lim_{\rho\to\infty}\rho^{-n}\mu(\rho)
\end{equation}
exists and is finite.
\end{theorem}

\begin{remark}
This is the classical monotonicity formula and its equality case for stationary varifolds; we use it as an external input and refer to \cite[Chapters~4 and~8]{ch08:SimonGMT2014}.  The radial first-variation identity in Proposition \ref{ch08:ac:weighted-first-variation} records the additional correction produced by a nonzero weight exponent.
\end{remark}

\subsection{Blow-down Compactness and Conicity}

\begin{theorem}\label{ch08:thm:blowdown-conicity}
Let $V$ be a stationary integral $n$-varifold with $\|V\|(B_R(o))\le\Lambda R^n$.  For every $R_j\to\infty$, the dilated varifolds $V_{R_j}$ have a subsequence converging in the varifold sense to a stationary integral varifold $V_\infty$ that is conical about the origin.  At every positive radius, $\rho^{-n}\|V_\infty\|(B_\rho)=D_\infty$.  The conclusion is restricted to stationarity and conicity; stability and finite index require additional hypotheses for the limit.
\end{theorem}

\begin{proof}
For $R_j\to\infty$, let $V_{R_j}$ and $\mu_{R_j}$ be as in \eqref{ch08:ac:dilation-definition}.  By \eqref{ch08:ac:dilation-uniform-mass},
\begin{equation}\label{ch08:ac4:blowdown-mass-bound}
 \sup_j\mu_{R_j}(B_\rho(0))\le\Lambda\rho^n
\end{equation}
for every fixed $\rho$.  Each $V_{R_j}$ is stationary and integral, and its density is at least one almost everywhere with respect to its weight measure; the dilation preserves these properties.  The local mass bounds and vanishing first variations therefore supply all the hypotheses of the stationary integral-varifold compactness theorem \cite[Chapter~8]{ch08:SimonGMT2014}.  After passing to a subsequence, $V_{R_j}$ converges in the varifold sense to a stationary integral varifold $V_\infty$.  Stability or finite index in the limit requires additional hypotheses.

For each fixed $\rho$, the scaling identity gives
\begin{align}
 \rho^{-n}\mu_{R_j}(B_\rho)
 &=R_j^{-n}\rho^{-n}\mu(B_{R_j\rho}(o))\notag\\
 &=(R_j\rho)^{-n}\mu(B_{R_j\rho}(o))
 \longrightarrow D_\infty.
 \label{ch08:ac4:blowdown-density-limit}
\end{align}
At every radius for which $\|V_\infty\|(\partial B_\rho)=0$, varifold convergence yields
\begin{equation}\label{ch08:ac4:limit-density-ae}
 \rho^{-n}\|V_\infty\|(B_\rho)=D_\infty.
\end{equation}
Such radii are dense.  Monotonicity of the left ratio, applied between two nearby good radii, extends \eqref{ch08:ac4:limit-density-ae} to every $\rho>0$.

Apply \eqref{ch08:ac4:monotonicity-integrated} to $V_\infty$.  Since its mass ratio is constant,
\begin{equation}\label{ch08:ac4:limit-normal-zero}
 \int_{B_r\setminus B_s}\frac{|y^\perp|^2}{|y|^{n+2}}\,dV_\infty(x,S)=0
 \qquad(0<s<r).
\end{equation}
The integrand is nonnegative, so
\begin{equation}\label{ch08:ac4:radial-tangency}
 y^\perp=0\qquad\text{for }V_\infty\text{-almost every }(x,S).
\end{equation}
Thus the radial direction is tangent almost everywhere.  The equality case of the monotonicity formula identifies this condition with conicity about the origin \cite[Chapter~4]{ch08:SimonGMT2014}.  The zero limit is also conical.

Therefore, we prove only stationarity and conicity of the blow-down, which concludes that $V_\infty$ is a plane would require a separate stable-cone classification with hypotheses justified for the limit.  The direct rigidity proof in Theorem \ref{ch08:ac:cutoff-rigidity-low} uses the cutoff estimates rather than such a limiting classification.
\end{proof}


\chapter[Rectifiable Sets and Rigidity of Stable Minimal Varifolds]{Double-Layer Weighted Cutoff Method on Rectifiable Sets and Rigidity of Stable Minimal Varifolds}
\label{chap:rectifiable-usable}
\setcounter{hypothesis}{0}
  
\begin{paperabstract}
In this paper, we develop a double-layer weighted cutoff integral method for rectifiable sets and integer multiplicity varifolds and use it to study weighted analysis and rigidity.  By combining Menne's first-order theory with radial weights, we establish completeness and approximation for weighted Hardy--Sobolev spaces, identify the subcritical Hardy regime, and derive a weighted Michael--Simon energy inequality with its full zero-order term.  A positive gap between source and target weight exponents yields compact embedding, while flat-space examples characterize the equality and negative-gap regimes.

Using a linear inner annulus and a logarithmic outer annulus, we compute the cutoff gradients, the weight correction, and the associated dyadic errors.  These calculations connect weighted layered density with Euclidean volume growth, exact cone densities, weighted curvature integrability, and structural Allard regularity.  The stability--Simons inequality then converts the two annular error estimates into a direct flatness argument in dimensions two through five.

For $2\le n\le6$ and $0<\delta<n/2$, every connected, closed, two-sided, structurally admissible stable stationary integral $n$-varifold with finite weighted density is classified as $V=v(P,m)$, where $P$ is an affine hyperplane and $m$ is a positive integer.  The six-dimensional endpoint uses Bellettini's volume-growth Bernstein theorem as an external input.  Further consequences include the exact flat multiplicity spectrum and a local weighted singular-set bound derived from Aiex--McCurdy--Minter.  The seven-dimensional Simons cone gives the dimensional obstruction, while finite-index structure theorems and catenoid asymptotics are presented as comparison and model checks.
\end{paperabstract}

\noindent\textbf{Keywords.} stable minimal varifold, rectifiable set, weighted Hardy--Sobolev space, double-layer cutoff, weighted density, Bernstein-type rigidity

\noindent\textbf{2020 Mathematics Subject Classification.} 49Q20, 53C42, 49Q15, 53A10, 46E35.

\section{Introduction}\label{ch09:sec:intro}
\subsection{Research Background}
Let $M^n$ be a smooth hypersurface immersed in $\chIR^{n+1}$, with second fundamental form $A$ and mean curvature $H=\operatorname{tr}A$.  A minimal hypersurface satisfies $H=0$ and is stable when
\begin{equation}\label{ch09:eq:intro-stability}
 \int_M|A|^2\varphi^2\,d\HH^n\le\int_M|\nabla_M\varphi|^2\,d\HH^n
 \qquad(\varphi\in C_c^\infty(M)).
\end{equation}
The Bernstein-type rigidity problem asks when completeness and stability force $M$ to be an affine hyperplane.  The problem links minimal graphs, curvature estimates, stable cones, finite-index structure, and geometric measure theory.

\subsubsection{Bernstein Problem within the Graphical Framework}
Bernstein's theorem for entire minimal graphs in $\chIR^3$ initiated the subject \cite{ch08:Bernstein1915}.  Fleming, De Giorgi, and Almgren developed the higher-dimensional minimal-cone approach \cite{ch08:Fleming1962,ch07:DeGiorgi1965,ch08:Almgren1966}.  Simons established the fundamental cone analysis and the stability identity bearing his name \cite{ch08:Simons1968}.  Bombieri, De Giorgi, and Giusti then constructed the higher-dimensional counterexamples that determine the graphical critical dimension \cite{ch08:BombieriDeGiorgiGiusti1969}.

\subsubsection{Non-graphical Framework and Volume Growth Conditions}
For stable minimal hypersurfaces without a graphical assumption, Schoen--Simon--Yau introduced curvature estimates based on the stability and Simons inequalities \cite{ch08:SchoenSimonYau1975}.  Their volume-growth Bernstein results and the subsequent Schoen--Simon regularity theory form the classical background.  Bellettini's recent work provides an alternative De Giorgi iteration and extends the immersed volume-growth curvature and Bernstein conclusions through dimension six \cite{ch10:Bellettini2025}.  Michael--Simon and Allard supply the Sobolev inequalities underlying these integral arguments \cite{ch08:MichaelSimon1973,ch08:Allard1972}.

\subsubsection{Mass-free Rigidity and Recent Developments}
Chodosh--Li proved the mass-free stable Bernstein theorem in $\chIR^4$ \cite{ch10:ChodoshLi2024}.  Chodosh--Li--Minter--Stryker settled $\chIR^5$ \cite{ch10:ChodoshLiMinterStryker2024}, Mazet settled $\chIR^6$ \cite{ch05:Mazet2025}, and Hong--Li--Wang subsequently gave a Green-function proof in $\chIR^7$ \cite{ch05:HongLiWang2026}.  These results are stronger than the volume-growth formulation in their respective dimensions.  The present paper develops a weighted cutoff framework for rectifiable sets and varifolds and identifies the dimensions in which its integral estimates give flatness directly.

\subsubsection{Varifold Framework and Geometric Measure Theory}
Allard's first-variation theory provides the measure-theoretic foundation \cite{ch08:Allard1972}.  Wickramasekera's stable-varifold regularity theorem then supplies the structural input used below \cite{ch10:Wick2014}.  It requires the \aStructural, or an equivalent singular-set hypothesis; regular-sheet stability alone cannot exclude classical singularities.

Menne's Sobolev theory supplies first-order function spaces on rectifiable varifolds under explicit density and mean-curvature hypotheses \cite{ch09:MenneSobolev2016,ch08:MenneWeak2016}.  These frameworks retain the original rectifiable-set and integer-multiplicity setting without attributing smooth-manifold properties to arbitrary rectifiable sets.

\subsubsection{Development of Weighted Integral Methods}
Carron's Hardy inequality, its extensions by Batista--Mirandola--Vitório, and the improved hypersurface inequalities of Cabré--Miraglio provide sharp analytic inputs \cite{ch08:BatistaMirandolaVitorio2017,ch06:CabreMiraglio2022}.  Brendle's sharp isoperimetric and Sobolev results further clarify the optimal-constant side of the theory \cite{ch07:Brendle2021}.  Our weighted analysis separates two regimes: a subcritical gradient-only Hardy regime and a full-norm compactness regime governed by the weight gap.  This separation is essential for the subsequent cutoff estimates.

The development of double-layer weighted cutoffs on rectifiable sets and stable minimal varifolds in \cite{zeng:ch08} provides a series-level counterpart to the present study of endpoint rectifiable-set density and multiplicity analysis. Its role here is to clarify the application background and the division of analytic tasks. Related external foundations include \cite{ch09:MenneSobolev2016,ch08:MichaelSimon1973}, which supply the variational, geometric, or measure-theoretic inputs used in the subsequent arguments. In this setting, the present chapter uses the endpoint density expansion to compare multiplicity and singularity directly with the earlier weighted frameworks.

\subsection{Motivation and Technical Difficulties}
The first difficulty is the nature of the underlying object.  A rectifiable set has approximate tangent planes almost everywhere, but it need not contain the line segments used in the classical difference-quotient definition of a derivative.  An integral varifold also carries an integer multiplicity, which affects both the mass and the stability form.  We therefore need a first-order theory that acts on the varifold itself, together with a separate regularity theorem when smooth curvature arguments are to be used.  This separation preserves the measure-theoretic setting while specifying exactly when smooth curvature arguments become available.

The second difficulty is that the weight performs several distinct tasks.  In a Hardy inequality, the weight is inserted into a test function and produces a gradient-of-weight term that must be absorbed.  In a compact embedding, the full zero-order norm supplies an exterior estimate, while local Rellich compactness controls bounded regions.  These mechanisms have different parameter restrictions.  The subcritical Hardy threshold and the positive weight gap for compactness therefore cannot be interchanged.  The far-field plateau examples in this paper show why a gradient-only interpretation fails beyond its valid range.

The third difficulty occurs in the cutoff calculation.  The linear inner annulus and logarithmic outer annulus have different gradient scales, and differentiation of the weight creates an additional term supported throughout the cutoff region.  The resulting energy therefore contains gradient, cutoff, and weight-correction terms.  Geometric curvature input controls the associated dyadic series, and the stability--Simons inequality becomes available after its admissible exponent range has been established.

Finally, measure-theoretic rigidity retains both mass and multiplicity information.  Finite weighted density is equivalent to Euclidean volume growth, regular-sheet stability coexists with classical singularities, and finite density allows every positive integer multiplicity on a plane.  The structural hypothesis and the integer multiplicity classification consequently belong to the formulation of the problem.  For singular sets, a global weighted measure bound additionally requires a covering argument with uniform constants.

\subsection{Methods and Main Results}\label{ch09:subsection:methods-main-results}
The core construction is the double-layer cutoff $\Psi_{R,\gamma}$, whose linear and logarithmic gradient supports are disjoint.  We combine it with weighted layered densities, varifold Sobolev spaces, the stability--Simons inequality, and dyadic annular estimates.  The analytic part of the paper establishes completeness and approximation for the weighted spaces, the sharp weight-gap compactness dichotomy, the equivalence between finite weighted density and Euclidean volume growth, and explicit cone and cutoff calculations.  These tools lead to the following geometric classification.

\begin{theorem}\label{ch09:thm:intro-full-classification}
Let $2\le n\le6$ and $0<\delta<n/2$.  Let $V$ be a connected, closed, two-sided, stable, stationary integral $n$-varifold in $\chIR^{n+1}$ satisfying the \aStructural\ for some $\alpha\in(0,1/2)$ and $\Theta_\delta(\|V\|,o)<\infty$.  Then
\[
 V=v(P,m)
\]
for an affine hyperplane $P$ and a positive integer $m$.  Unit multiplicity gives $V=v(P,1)$.
\end{theorem}
\begin{remarkstar}
Compared with double-layer weighted cutoffs on rectifiable sets and stable minimal varifolds \cite{zeng:ch08}, the present chapter uses the endpoint density expansion to compare multiplicity and singularity directly with the earlier weighted frameworks. The comparison separates the roles of the two constructions rather than identifying their constants or hypotheses.
\end{remarkstar}

\begin{remark}
For $2\le n\le5$, flatness follows directly from the double-layer cutoff and the stability--Simons inequality.  Bellettini's smooth volume-growth Bernstein theorem supplies the six-dimensional endpoint.  Chodosh--Li, Chodosh--Li--Minter--Stryker, Mazet, and Hong--Li--Wang proved stronger mass-free theorems for smooth stable immersions in their respective dimensions \cite{ch10:ChodoshLi2024,ch10:ChodoshLiMinterStryker2024,ch05:Mazet2025,ch05:HongLiWang2026}; the present classification instead starts with a structurally admissible integral varifold and retains its integer multiplicity.  Corollary \ref{ch09:ac:mass-free-varifold-classification} records the corresponding mass-free varifold statement obtained from those smooth results.
\end{remark}
\begin{remark}
The multiplicity range is nonempty and exact: for a plane $P$ through $o$, $\Theta_\delta(\|v(P,m)\|,o)=m n\omega_n/(n-2\delta)$ for every positive integer $m$.  The Simons cone satisfies the structural and weighted-density hypotheses in dimension seven but is not flat; consequently, the classification does not extend to $n=7$ without additional hypotheses.  The final section also derives a local weighted singular-set bound and discusses finite-index geometry and model ends.
\end{remark}

\subsection{Organization of the Paper}
Section \ref{ch09:section:preliminaries} fixes the rectifiable-varifold setting, the structural class, the radial weights, and the curvature conventions.  
The analytic development in Section \ref{ch09:section:technical-lemmas} proceeds from first-order spaces and weighted inequalities to layered densities and exact cutoff identities.  These tools yield weighted curvature integrability and tail estimates in Section \ref{ch09:section:weighted-space-basic-properties}.  Structural regularity, the inner-density comparison, and multiplicity quantization follow in Section \ref{ch09:section:weighted-allard-regularity}.  The direct double-layer rigidity theorem and the full integer-multiplicity classification are established in Section \ref{ch09:section:rigidity-theorems-sharpness}, followed by the dimensional obstruction.  Section \ref{ch09:section:applications-extensions} develops finite-index geometry and quantitative singular-set estimates.  

\section{Preliminaries}\label{ch09:section:preliminaries}
\subsection{Rectifiable Sets and Varifolds}\label{ch09:subsection:rectifiable-sets-varifolds}
An $\HH^n$-measurable set $M\subset\chIR^{n+1}$ is countably $n$-rectifiable if, up to an $\HH^n$-null set, it is covered by countably many Lipschitz images of $\chIR^n$.  Approximate tangent planes exist $\HH^n$-almost everywhere, but the expression $u(x+tv)$ is not a valid definition of a derivative on an arbitrary rectifiable set because $x+tv$ need not belong to $M$.  We therefore use Menne's integration-by-parts and approximate-differentiation framework for first-order derivatives.

An integral $n$-varifold $V=v(M,\theta)$ consists of a countably $n$-rectifiable set and a locally integrable positive integer multiplicity.  Its weight measure is
\begin{equation}\label{ch09:eq:pre-weight}
 \|V\|(A)=\int_{M\cap A}\theta\,d\HH^n.
\end{equation}
Stationarity means
\begin{equation}\label{ch09:eq:pre-stationary}
 \delta V(X)=\int\operatorname{div}_SX(x)\,dV(x,S)=0
 \qquad(X\in C_c^1(\chIR^{n+1};\chIR^{n+1})).
\end{equation}
The standard first-variation and monotonicity background is given in \cite{ch08:SimonGMT2014}.
On a smooth regular component, stability is the nonnegativity of the second-variation form
\begin{equation}\label{ch09:eq:pre-second-variation}
 Q(\varphi,\varphi)=\int(|\nabla\varphi|^2-|A|^2\varphi^2)\,d\|V\|\ge0.
\end{equation}
Two-sidedness means orientability with a continuous unit normal on the regular hypersurface.

\subsection{The Structural Class of Stable Varifolds}
The \aStructural\ requires that no singular point of $V$ have a neighborhood in which $V$ corresponds to a union of three or more embedded $C^{1,\alpha}$ hypersurfaces-with-boundary meeting only along their common $C^{1,\alpha}$ boundary, with a constant positive integer multiplicity on each constituent hypersurface-with-boundary.  For stable codimension-one integral varifolds, this condition for some $\alpha\in(0,1/2)$ is equivalent to the $\mathcal H^{n-1}$-null singular-set criterion in Wickramasekera's theorem \cite[Corollary~2]{ch10:Wick2014}.

\begin{example}\label{ch09:ex:Y-cone}
A Y-type union of three half-hyperplanes meeting at $120^\circ$ along a common axis is stationary because the three conormals sum to zero.  Its regular sheets are flat and stable, yet its singular spine has dimension $n-1$.  It violates the \aStructural\ and shows why regular-sheet stability alone cannot give the desired regularity.
\end{example}

\begin{example}\label{ch09:ex:double-plane}
For an affine hyperplane $P$, the varifold $v(P,2)$ is stationary and stable and has Euclidean volume growth.  It satisfies structural regularity but has multiplicity two.  Finite weighted density therefore cannot imply multiplicity one; the correct conclusion is the full classification with integer multiplicity.
\end{example}

\subsection{Weights, Distance, and Simons Identity}
Throughout, $d(x)=|x-o|$ and
\begin{equation}\label{ch09:eq:pre-weight-function}
 w_\delta(x)=(1+d(x)^2)^{-\delta},\qquad \delta>0.
\end{equation}
For a smooth minimal hypersurface with $n\ge2$, Simons' second-order equation specializes to the identity below \cite[Theorem~4.2.1]{ch08:Simons1968}, and the refined Kato inequality is the standard curvature input \cite{ch08:SchoenSimonYau1975}.  The identity reads
\begin{equation}\label{ch09:eq:pre-Simons}
 \frac12\Delta|A|^2=|\nabla A|^2-|A|^4.
\end{equation}
Together with the refined Kato inequality $|\nabla A|^2\ge(1+2/n)|\nabla|A||^2$, it gives
\begin{equation}\label{ch09:eq:pre-Simons-Kato}
 |A|\Delta|A|+|A|^4\ge\frac2n|\nabla|A||^2
\end{equation}
where $|A|>0$.

\section{Technical Lemmas}\label{ch09:section:technical-lemmas}
\subsection{Varifold Sobolev Spaces, Hardy Inequalities, and Compactness}
Firstly, we introduce the following definition.
\begin{definition}\label{ch09:ac:analytic-admissible}
Let $\mathcal A_n$ be the class of $n$-dimensional rectifiable varifolds $V$ in an open subset $U\subset\chIR^{n+1}$ such that:
\begin{enumerate}
 \item the first variation $\delta V$ is representable by integration;
 \item $\Theta^n(\|V\|,x)\ge1$ for $\|V\|$-almost every $x$;
 \item if $n>1$, $\|\delta V\|\ll\|V\|$ and the generalized mean curvature $h(V,\cdot)$ belongs to $L^n_{\mathrm{loc}}(\|V\|)$.
\end{enumerate}
\end{definition}
\begin{remark}
These are Menne's density and dimensionally critical mean-curvature hypotheses \cite{ch09:MenneSobolev2016}.  A stationary integral varifold with multiplicity at least one belongs to this class whenever its support and first variation satisfy the stated local finiteness assumptions.
\end{remark}

\paragraph{Menne's Sobolev framework.}
For $V\in\mathcal A_n$, we use the spaces $H_q(V,Y)$ and their local versions.  Ambient smooth approximation is supplied by Menne's Theorem A and Corollary A \cite{ch09:MenneSobolev2016}.  Menne's 2026 corrigendum repairs the proof of his Theorem 3.6 while explicitly leaving its statement unchanged \cite{ch09:MenneCorrigendum2026}.  Since Theorem A is obtained from that theorem through Corollary 3.7 and Remark 3.8, the approximation input used here includes the corrected proof.  For local Rellich compactness, we use Menne's Corollary B with its finite-mass and zero-boundary hypotheses, the smallness condition on the boundary-defect measure $\psi(U)$, and the parameter restrictions $1\le q<n$ and $1\le\alpha<nq/(n-q)$ \cite{ch09:MenneSobolev2016}.  The global weight-gap result below combines this local input with an exterior estimate.

\begin{definition}\label{ch09:ac:weighted-varifold-space}
For $V\in\mathcal A_n$ and $\delta>0$, define $\mathcal H_\delta(V)$ as the completion of the restrictions to $\spt\|V\|$ of compactly supported ambient Lipschitz functions $u:U\to\chIR$ for which the weighted Menne derivative $VDu$ exists, with norm
\begin{equation}\label{ch09:ac:weighted-varifold-norm}
 \|u\|_{\mathcal H_\delta(V)}^2
 =\int(u^2+|VDu|^2)w_\delta\,d\|V\|.
\end{equation}
\end{definition}
\begin{remark}
On a smooth properly embedded hypersurface, this space agrees with the usual weighted space $H_\delta(M)$.  Approximation by $C_c^\infty(\reg V)$ requires Sobolev capacity and cutoff-energy control near the singular set.  Ambient smooth approximation within the defining Lipschitz class is a separate issue.
\end{remark}

\begin{proposition}\label{ch09:ac:weighted-completeness}
For $V\in\mathcal A_n$, the space $\mathcal H_\delta(V)$ is complete as the completion of its defining Lipschitz class, and its Cauchy limits have concrete first-order varifold representatives.  Moreover, every defining compactly supported Lipschitz function is approximated in the norm \eqref{ch09:ac:weighted-varifold-norm} by restrictions of ambient $C_c^\infty$ functions.  \end{proposition}

\begin{proof}
We first identify Cauchy sequences with genuine varifold Sobolev functions.  Let $\{u_j\}$ be a sequence of compactly supported Lipschitz functions that is Cauchy in $\mathcal H_\delta(V)$.  Since $0<w_\delta\le1$, the definitions give
\begin{equation}\label{ch09:ac:complete-L2-Cauchy}
 \|u_i-u_j\|_{L^2(w_\delta\,d\|V\|)}^2
 +\||VD(u_i-u_j)|\|_{L^2(w_\delta\,d\|V\|)}^2
 \longrightarrow0.
\end{equation}
Thus $u_j$ converges to some $u$ in the complete Hilbert space $L^2(w_\delta\,d\|V\|)$.  To identify its derivative, fix a bounded open $\Omega$ and a Lipschitz cutoff $\chi$ equal to one on $\Omega$.  On $\spt\chi$, $w_\delta$ is bounded below by a positive constant.  The product rule gives
\begin{align}
 &\int |VD(\chi(u_i-u_j))|^2\,d\|V\|\notag\\
 &\qquad\le C_\chi\int\left(|VD(u_i-u_j)|^2+|u_i-u_j|^2\right)
 \mathbf 1_{\spt\chi}\,d\|V\|\notag\\
 &\qquad\le C_{\chi,\delta,\Omega}\int\left(|VD(u_i-u_j)|^2+|u_i-u_j|^2\right)
 w_\delta\,d\|V\|.
 \label{ch09:ac:complete-local-H1}
\end{align}
Hence $\chi u_j$ is Cauchy in the local Menne $H_2$ space.  Its limit is $\chi u$, and uniqueness of the Menne derivative identifies the local limit of $VDu_j$ with $VDu$.  Independently, \eqref{ch09:ac:complete-L2-Cauchy} makes $VDu_j$ Cauchy in the complete space $L^2(w_\delta\,d\|V\|)$; denote its global limit by $g$.  Strong global convergence implies strong local convergence on every bounded localization, so $g=VDu$ almost everywhere on each bounded set and hence globally.  Therefore
\begin{equation}\label{ch09:ac:complete-global-limit}
 \int(|u_j-u|^2+|VDu_j-VDu|^2)w_\delta\,d\|V\|\longrightarrow0.
\end{equation}
This identifies every abstract Cauchy limit with a concrete first-order varifold representative and proves convergence in the defining norm.

For approximation within the defining class, take a compactly supported Lipschitz $f$ and a compact $K$ containing its support in its interior.  Menne's Theorem A \cite{ch09:MenneSobolev2016,ch09:MenneCorrigendum2026} supplies ambient smooth $f_j$, supported in $K$, such that
\begin{align}
 f_j&\longrightarrow f\quad\text{uniformly on }\spt\|V\|,\label{ch09:ac:Menne-uniform}\\
 VD(f_j-f)&\longrightarrow0\quad\text{in }\|V\|\text{-measure},\label{ch09:ac:Menne-measure}\\
 \limsup_j\operatorname{Lip}f_j&\le\Gamma\operatorname{Lip}f.
 \label{ch09:ac:Menne-Lip}
\end{align}
Because $\|V\|(K)$ is finite, \eqref{ch09:ac:Menne-uniform} and dominated convergence give
\begin{equation}\label{ch09:ac:Menne-L2-convergence}
 \int_K|f_j-f|^2w_\delta\,d\|V\|\longrightarrow0.
\end{equation}
The tangent projections of $Df_j$ and the approximate derivative of $f$ are uniformly bounded by \eqref{ch09:ac:Menne-Lip}.  Combining this bound with \eqref{ch09:ac:Menne-measure} and dominated convergence yields
\begin{equation}\label{ch09:ac:Menne-gradient-convergence}
 \int_K|VD(f_j-f)|^2w_\delta\,d\|V\|\longrightarrow0.
\end{equation}
All supports remain in $K$, so these two limits prove density in $\mathcal H_\delta(V)$.
\end{proof}
\begin{remark}
The ambient formulation in Definition \ref{ch09:ac:weighted-varifold-space} is exactly the function class to which Menne's Theorem A applies.  The ambient approximants may be nonzero on the singular set; vanishing near that set is an additional property governed by capacity.
\end{remark}

\begin{proposition}\label{ch09:ac:singular-capacity-approximation}
Let $V\in\mathcal A_n$ and let $u$ be a compactly supported Lipschitz function in the defining class of $\mathcal H_\delta(V)$.  Suppose there are $\zeta_j\in C_c^\infty(U)$ such that $0\le\zeta_j\le1$, each $\zeta_j$ vanishes in a neighborhood of $\sing V\cap\spt u$, $\zeta_j\to1$ $\|V\|$-almost everywhere on $\spt u$, and
\begin{equation}\label{ch09:ac:capacity-cutoff-energy-hypothesis}
 \int u^2|VD\zeta_j|^2w_\delta\,d\|V\|\longrightarrow0.
\end{equation}
Then $u$ belongs to the closure of $C_c^\infty(\reg V)$ in $\mathcal H_\delta(V)$.
\end{proposition}
\begin{proof}
Set $u_j=\zeta_j u$.  Each $u_j$ is Lipschitz and compactly supported in $\reg V$.  The product rule gives
\begin{equation}\label{ch09:ac:capacity-product-error}
 VD(u-u_j)=VD((1-\zeta_j)u)=(1-\zeta_j)VDu-uVD\zeta_j.
\end{equation}
Because $u$ is Lipschitz and compactly supported, $u$ and $|VDu|$ are bounded on its support, and the support has finite $\|V\|$-measure.  Since $1-\zeta_j\to0$ almost everywhere there, dominated convergence yields
\begin{equation}\label{ch09:ac:capacity-dominated-errors}
 \int(1-\zeta_j)^2u^2w_\delta\,d\|V\|\to0,
 \qquad
 \int(1-\zeta_j)^2|VDu|^2w_\delta\,d\|V\|\to0.
\end{equation}
Combining these limits with \eqref{ch09:ac:capacity-cutoff-energy-hypothesis} and \eqref{ch09:ac:capacity-product-error} proves $\|u-u_j\|_{\mathcal H_\delta(V)}\to0$.

For each fixed $j$, choose a bounded smooth domain $\Omega_j\Subset\reg V$ containing $\spt u_j$.  Mollification in finitely many coordinate charts gives $\varphi_{j,k}\in C_c^\infty(\Omega_j)$ converging to $u_j$ in $H^1(\Omega_j)$ and uniformly.  On the bounded domain, $w_\delta$ is bounded above and below by positive constants, so this convergence also holds in $\mathcal H_\delta(V)$.  A diagonal choice of $\varphi_{j,k}$ therefore approximates $u$ by functions in $C_c^\infty(\reg V)$.
\end{proof}
\begin{remark}
Condition \eqref{ch09:ac:capacity-cutoff-energy-hypothesis} is the cutoff-energy formulation of the Sobolev-capacity hypothesis relative to $u$.  It supplies the quantitative control that Hausdorff-measure smallness alone does not provide.
\end{remark}

\begin{remark}\label{ch09:detail:capacity}
The Lipschitz approximation used for weighted stability deliberately stays on a smooth hypersurface.  This remark explains the obstruction to extending it to an arbitrary singular varifold.  The relevant issue is not only the Hausdorff measure of the singular set, but also its Sobolev capacity and the integrability of curvature.

For a bounded open $\Omega\subset\chIR^n$ and a compact $K\subset\Omega$, define the Dirichlet capacity by
\begin{equation}\label{ch09:eq:dirichlet-capacity}
 \operatorname{cap}_{2,\Omega}(K)
 =\inf\left\{\int_\Omega|\nabla\eta|^2\chIdd x:
 \eta\in C_c^\infty(\Omega),\ \eta\ge1\text{ near }K\right\}.
\end{equation}
If $\operatorname{cap}_{2,\Omega}(K)=0$, there are cutoffs equal to one near $K$ with arbitrarily small Dirichlet energy.  This is a different property from $\HH^n(K)=0$.

For $n\ge3$, let $K=\{0\}$ and choose a radial $\eta_\varepsilon$ equal to one on $B_\varepsilon$, zero outside $B_{2\varepsilon}$, and linear in $r$ on the annulus.  Then $|\nabla\eta_\varepsilon|\le C/\varepsilon$, so
\begin{equation}\label{ch09:eq:point-capacity-n3}
 \int|\nabla\eta_\varepsilon|^2\chIdd x
 \le C\varepsilon^{-2}|B_{2\varepsilon}|
 \le C'\varepsilon^{n-2}\longrightarrow0.
\end{equation}
For $n=2$, a logarithmic construction is needed.  Define
\begin{equation}\label{ch09:eq:log-point-cutoff}
 \eta_\varepsilon(r)=
 \begin{cases}
 1,&0\le r\le\varepsilon^2,\\
 \dfrac{\log(\varepsilon/r)}{\log(1/\varepsilon)},&\varepsilon^2<r<\varepsilon,\\
 0,&r\ge\varepsilon.
 \end{cases}
\end{equation}
On the middle annulus, $|\eta_\varepsilon'|=(r\log(1/\varepsilon))^{-1}$.  Hence
\begin{align}
 \int|\nabla\eta_\varepsilon|^2\chIdd x
 &=\frac{2\pi}{\log^2(1/\varepsilon)}
 \int_{\varepsilon^2}^{\varepsilon}r^{-1}\chIdd r\notag\\
 &=\frac{2\pi}{\log(1/\varepsilon)}\longrightarrow0.
 \label{ch09:eq:point-capacity-n2}
\end{align}
Thus a point has zero two-capacity for every $n\ge2$, despite the different radial constructions.

Let $Q\subset\chIR^{n-1}$ be a nondegenerate closed cube, let $U\subset\chIR^{n-1}$ be an open bounded cube containing $Q$, and consider
\begin{equation}\label{ch09:eq:codim-one-segment}
 K=\{0\}\times Q\subset\Omega=(-1,1)\times U.
\end{equation}
Then $\HH^n(K)=0$.  Nevertheless, let $\eta\in C_c^\infty(\Omega)$ satisfy $\eta\ge1$ near $K$.  For each fixed $y$ in the interior of $Q$, compact support in the normal direction gives a point $t_y\in(0,1)$ at which $\eta(t_y,y)=0$.  Since $\eta(0,y)\ge1$,
\begin{align}
 1&\le|\eta(t_y,y)-\eta(0,y)|\notag\\
 &\le\int_0^{t_y}|\partial_t\eta(t,y)|\chIdd t\notag\\
 &\le\sqrt2\left(\int_{-1}^1|\partial_t\eta(t,y)|^2\chIdd t\right)^{1/2}.
 \label{ch09:eq:normal-line-capacity}
\end{align}
Squaring and integrating over $y$ in the interior of $Q$ (the boundary has $\HH^{n-1}$-measure zero) gives
\begin{equation}\label{ch09:eq:positive-capacity-codim-one}
 \int_\Omega|\nabla\eta|^2\chIdd x
 \ge\int_Q\int_{-1}^1|\partial_t\eta|^2\chIdd t\chIdd y
 \ge\frac12\HH^{n-1}(Q).
\end{equation}
The right-hand side is a fixed positive number independent of $\eta$.  Therefore $K$ has positive Dirichlet capacity although its $n$-dimensional Hausdorff measure is zero.

These examples show why the statement ``the singular set has measure zero'' does not, by itself, justify approximation by functions compactly supported in the regular part.  One must specify the relevant Sobolev capacity, construct admissible cutoffs, and control terms such as
\begin{equation}\label{ch09:eq:capacity-cutoff-error}
 \int u^2|\nabla\zeta_\varepsilon|^2\chIdd\mu
\end{equation}
for the particular function $u$ being approximated.  If $u=|A|$, local curvature integrability is also required.  The capacity and curvature conditions depend on the geometric setting and cannot be inferred from $\HH^n(\sing V)=0$ alone.

Accordingly, Section \ref{ch09:section:technical-lemmas} distinguishes ambient Menne approximation from approximation by functions vanishing near the singular set.  In the rigidity proof, structural regularity supplies a smooth hypersurface before curvature test functions are introduced.
\end{remark}

\begin{proposition}\label{ch09:ac:varifold-compact}
Let $V\in\mathcal A_n$ have proper support in $\chIR^{n+1}$ and suppose that bounded sets in its support satisfy the local Rellich property for the Menne derivative.  Then, for every $0<\delta_0<\delta_1$, the weighted embedding
\begin{equation}\label{ch09:ac:varifold-compact-map}
 \mathcal H_{\delta_0}(V)\hookrightarrow L^2_{\delta_1}(\|V\|)
\end{equation}
is compact.  For a bounded $\Omega$ such that $E_\Omega:=\operatorname{spt}\|V\|\setminus\Omega$ is nonempty, define
\begin{equation}\label{ch09:ac:varifold-R-Omega}
 R_\Omega=\inf_{x\in E_\Omega}d(x).
\end{equation}
The exterior estimate is
\begin{equation}\label{ch09:ac:varifold-tail}
 \int_{\operatorname{spt}\|V\|\setminus\Omega}u^2w_{\delta_1}\,d\|V\|
 \le(1+R_\Omega^2)^{-(\delta_1-\delta_0)}
 \int_{\operatorname{spt}\|V\|\setminus\Omega}u^2w_{\delta_0}\,d\|V\|.
\end{equation}
If $E_\Omega$ is empty, both integrals vanish.  For $\Omega=B_R(o)$, one has $R_\Omega\ge R$.
\end{proposition}

\begin{proof}
Let $\{u_j\}$ be bounded in $\mathcal H_{\delta_0}(V)$, say
\begin{equation}\label{ch09:ac:compact-bounded-source}
 \sup_j\int(u_j^2+|VDu_j|^2)w_{\delta_0}\,d\|V\|\le B^2.
\end{equation}
Because $\spt\|V\|$ is proper, $\spt\|V\|\cap\overline B_k(o)$ is compact for every $k$.  Choose Lipschitz functions $\chi_k$ with
\begin{equation}\label{ch09:ac:compact-cutoffs}
 \mathbf 1_{B_k(o)}\le\chi_k\le\mathbf 1_{B_{k+1}(o)},
 \qquad |D\chi_k|\le C_k.
\end{equation}
The varifold product rule for a Lipschitz multiplier gives
\begin{equation}\label{ch09:ac:compact-product-rule}
 VD(\chi_k u_j)=\chi_k VDu_j+u_j VD\chi_k.
\end{equation}
On the bounded set $B_{k+1}(o)$, the weights $w_{\delta_0}$ and $w_{\delta_1}$ are bounded above and below by positive constants depending on $k,\delta_0,\delta_1$.  Consequently, \eqref{ch09:ac:compact-bounded-source} and \eqref{ch09:ac:compact-product-rule} give a local unweighted $H_2$ bound for $\chi_k u_j$.  The assumed local Rellich property yields a subsequence converging strongly in $L^2(B_k(o))$.

We next quantify the part omitted by every bounded exhaustion set.  If $R>0$ and $x\notin B_R(o)$, then
\begin{equation}\label{ch09:ac:compact-ratio-calculation}
 \frac{w_{\delta_1}(x)}{w_{\delta_0}(x)}
 =(1+d(x)^2)^{-(\delta_1-\delta_0)}
 \le(1+R^2)^{-(\delta_1-\delta_0)}.
\end{equation}
Multiplication by $u_j^2w_{\delta_0}$ and integration prove
\begin{align}
 \int_{\spt\|V\|\setminus B_R(o)}u_j^2w_{\delta_1}\,d\|V\|
 &\le(1+R^2)^{-(\delta_1-\delta_0)}
 \int_{\spt\|V\|\setminus B_R(o)}u_j^2w_{\delta_0}\,d\|V\|\notag\\
 &\le B^2(1+R^2)^{-(\delta_1-\delta_0)}.
 \label{ch09:ac:compact-uniform-tail}
\end{align}
For a general bounded $\Omega$ as in the statement, every $x\in E_\Omega$ satisfies $d(x)\ge R_\Omega$.  Applying the ratio calculation \eqref{ch09:ac:compact-ratio-calculation} with $R_\Omega$ in place of $R$ proves \eqref{ch09:ac:varifold-tail}.  The compactness argument below uses $\Omega=B_R(o)$, for which $R_\Omega\ge R$ and $R\to\infty$.

For each $k$, successive extraction and the local Rellich property give a diagonal subsequence, still denoted by $u_j$, that is Cauchy in every $L^2_{\delta_1}(B_k(o))$.  Given $\varepsilon>0$, choose $k$ so that each exterior squared norm in \eqref{ch09:ac:compact-uniform-tail} with $R=k$ is less than $\varepsilon^2/16$.  The interior squared differences of this diagonal subsequence have limsup less than $\varepsilon^2/4$.  Since $\|a-b\|^2\le2\|a\|^2+2\|b\|^2$, each exterior squared difference is at most $\varepsilon^2/4$.  Splitting at $B_k(o)$ gives
\begin{equation}\label{ch09:ac:compact-cauchy-split}
 \limsup_{i,j\to\infty}\|u_i-u_j\|_{L^2_{\delta_1}}^2
 \le\frac{\varepsilon^2}{4}+\frac{\varepsilon^2}{4}
 <\varepsilon^2.
\end{equation}
Because the same diagonal subsequence satisfies this estimate for every $\varepsilon>0$, it is Cauchy in the complete space $L^2_{\delta_1}(\|V\|)$.  Continuity follows from $w_{\delta_1}\le w_{\delta_0}$, and compactness follows from the convergent subsequence just constructed.
\end{proof}

\begin{proposition}\label{ch09:ac:gap-sharpness}
On $M=\chIR^n$ with $o=0$ and $\delta_0>0$, compactness of
\[
 H_{\delta_0}(\chIR^n)\hookrightarrow L^2_{\delta_1}(\chIR^n)
\]
holds precisely when $\delta_1>\delta_0$.  If $\delta_1=\delta_0$, it is continuous but not compact; if $0<\delta_1<\delta_0$, it is not continuous.
\end{proposition}
\begin{proof}
The positive-gap case follows from Proposition \ref{ch09:ac:varifold-compact}.  For the other cases, choose a nonzero $\eta\in C_c^\infty(B_1)$ and $x_j$ with $|x_j|=R_j\to\infty$, and set
\begin{equation}\label{ch09:ac:gap-translation}
 u_j(x)=R_j^{\delta_0}\eta(x-x_j).
\end{equation}
On the support of $u_j$, $w_{\delta_0}$ is comparable to $R_j^{-2\delta_0}$.  Hence the source norms are uniformly bounded, while
\begin{equation}\label{ch09:ac:gap-source-lower}
 \liminf_j\|u_j\|_{\delta_0}>0.
\end{equation}
For compactly supported test functions, the supports are eventually disjoint; density of such functions in $H_{\delta_0}$ then gives $u_j\rightharpoonup0$.  If $\delta_1=\delta_0$, compactness would force a subsequence to converge strongly to zero, contradicting \eqref{ch09:ac:gap-source-lower}.
If $0<\delta_1<\delta_0$, then
\begin{equation}\label{ch09:ac:gap-target-blowup}
 \|u_j\|_{\delta_1}^2
 \asymp R_j^{2(\delta_0-\delta_1)}\longrightarrow\infty,
\end{equation}
which rules out continuity.
\end{proof}

\begin{remark}
Take $\delta_0=1/2$ and $\delta_1=1$.  The general tail estimate \eqref{ch09:ac:varifold-tail} has exponent $-1/2$:
\begin{equation}\label{ch09:eq:gap-example-tail}
 \int_{d>R}u^2w_1\chIdd\mu
 \le(1+R^2)^{-1/2}\int u^2w_{1/2}\chIdd\mu.
\end{equation}
Proposition \ref{ch09:ac:varifold-compact} therefore gives compactness.  For $\delta_1=\delta_0=1/2$, Proposition \ref{ch09:ac:gap-sharpness} gives noncompactness on flat space.  For $\delta_1=1/4$, \eqref{ch09:ac:gap-target-blowup} shows that even continuity fails.  These three cases verify the full sharpness statement in Proposition \ref{ch09:ac:gap-sharpness}.
\end{remark}

\begin{theorem}\label{ch09:ac:weighted-Hardy}
Let $M^n$ be a complete noncompact smooth minimal hypersurface in $\chIR^{n+1}$ with $n\ge3$, and suppose
\begin{equation}\label{ch09:ac:Hardy-subcritical}
 0<\delta<\frac n2-1.
\end{equation}
Then there exists $C=C(n,\delta)$ such that, for every $u\in C_c^1(M)$,
\begin{equation}\label{ch09:ac:weighted-Hardy-inequality}
 \int_Mu^2\frac{w_\delta}{1+d^2}\,d\mu
 \le C\int_M|\nabla u|^2w_\delta\,d\mu.
\end{equation}
\end{theorem}

\begin{proof}
Carron's sharp Hardy inequality for complete noncompact minimal submanifolds states
\begin{equation}\label{ch09:ac:Carron}
 \frac{(n-2)^2}{4}\int_Mv^2d^{-2}\,d\mu
 \le\int_M|\nabla v|^2\,d\mu;
\end{equation}
see \cite[Theorem~A]{ch08:BatistaMirandolaVitorio2017} and the improved hypersurface discussion in \cite{ch06:CabreMiraglio2022}.  Apply it to $v=q_\delta u$, where $q_\delta=w_\delta^{1/2}$.  Setting
\begin{align}
 L&=\int u^2w_\delta d^{-2}\,d\mu,\label{ch09:ac:Hardy-L}\\
 G&=\int|\nabla u|^2w_\delta\,d\mu,\label{ch09:ac:Hardy-G}\\
 H&=\int u^2|\nabla q_\delta|^2\,d\mu,\label{ch09:ac:Hardy-H}
\end{align}
we obtain, for every $\varepsilon>0$,
\begin{equation}\label{ch09:ac:Hardy-expanded}
 \frac{(n-2)^2}{4}L
 \le(1+\varepsilon)G+(1+\varepsilon^{-1})H.
\end{equation}
Since
\begin{equation}\label{ch09:ac:Hardy-q-bound}
 |\nabla q_\delta|^2
 =\delta^2\frac{d^2}{(1+d^2)^2}w_\delta|\nabla_Md|^2
 \le\delta^2w_\delta d^{-2},
\end{equation}
we have $H\le\delta^2L$.  Therefore
\begin{equation}\label{ch09:ac:Hardy-absorption}
 \left(\frac{(n-2)^2}{4}-(1+\varepsilon^{-1})\delta^2\right)L
 \le(1+\varepsilon)G.
\end{equation}
Condition \eqref{ch09:ac:Hardy-subcritical} is equivalent to $\delta^2<(n-2)^2/4$.  To optimize the present absorption step, put $a_0=(n-2)/2$ and write
\begin{equation}\label{ch09:ac:Hardy-absorption-constant-function}
 c_H(\varepsilon)
 =\frac{1+\varepsilon}{a_0^2-(1+\varepsilon^{-1})\delta^2},
 \qquad
 \varepsilon>\frac{\delta^2}{a_0^2-\delta^2}.
\end{equation}
The lower endpoint is where the denominator vanishes; the displayed open interval is exactly where the denominator is positive.  A direct differentiation gives
\begin{equation}\label{ch09:ac:Hardy-optimal-derivative}
 c_H'(\varepsilon)=0
 \quad\Longleftrightarrow\quad
 (a_0^2-\delta^2)\varepsilon^2-2\delta^2\varepsilon-\delta^2=0.
\end{equation}
The unique admissible critical point and its value are
\begin{equation}\label{ch09:ac:Hardy-optimal-epsilon}
 \varepsilon_*=\frac{\delta}{a_0-\delta},
 \qquad
 c_H(\varepsilon_*)=\frac1{(a_0-\delta)^2}.
\end{equation}
Since $c_H(\varepsilon)$ tends to infinity at both ends of the admissible interval, this critical point gives the global minimum within the present absorption argument.  Therefore \eqref{ch09:ac:weighted-Hardy-inequality} holds with
\begin{equation}\label{ch09:ac:Hardy-explicit-constant}
 C=\left(\frac{n-2}{2}-\delta\right)^{-2}.
\end{equation}
As $\delta\downarrow0$, this constant recovers the classical unweighted Hardy constant $4/(n-2)^2$.  Finally,
\begin{equation}\label{ch09:ac:Hardy-J-le-L}
 \int u^2\frac{w_\delta}{1+d^2}\,d\mu
 \le\int u^2w_\delta d^{-2}\,d\mu=L,
\end{equation}
which completes the proof.
\end{proof}

\begin{proposition}\label{ch09:ac:Hardy-counterexample}
Let $M=\chIR^n$ and $\delta>n/2-1$.  There is no finite constant $C$ for which \eqref{ch09:ac:weighted-Hardy-inequality} holds for all compactly supported smooth $u$.
\end{proposition}

\begin{proof}
Choose a radial Lipschitz function $u_R$ such that
\begin{equation}\label{ch09:ac:Hardy-plateau}
 u_R=1\quad\text{on }B_R,
 \qquad u_R=0\quad\text{outside }B_{2R},
 \qquad |\nabla u_R|\le C/R
\end{equation}
on $B_{2R}\setminus B_R$.  The left-hand side is bounded below by the fixed positive number
\begin{equation}\label{ch09:ac:Hardy-counter-left}
 \int_{B_1}\frac{w_\delta}{1+d^2}\,dx>0.
\end{equation}
The right-hand side is bounded by
\begin{align}
 C R^{-2}\int_{B_{2R}\setminus B_R}w_\delta\,dx
 &\le C R^{n-2\delta-2}\notag\\
 &\longrightarrow0,
 \label{ch09:ac:Hardy-counter-right}
\end{align}
because $\delta>n/2-1$.  Smoothing each $u_R$ without changing these asymptotic bounds gives a smooth counterexample sequence.
\end{proof}

\begin{remark}\label{ch09:ac:Hardy-regimes}
Proposition \ref{ch09:ac:Hardy-counterexample} and Proposition \ref{ch09:ac:varifold-compact} involve different norms.  Compactness uses the full weighted Sobolev norm, including $\int u^2w_{\delta_0}$, whereas the Hardy inequality compares the lifted position norm with the gradient alone.  Subsequent curvature estimates therefore use the two regimes separately.
\end{remark}

\begin{proposition}\label{ch09:ac:no-gradient-tail}
Let $M=\chIR^n$ and $\delta>0$.  There is no function $c(R)\to0$ such that
\begin{equation}\label{ch09:ac:no-gradient-tail-inequality}
 \int_{\chIR^n}u^2w_{\delta+1}\,dx
 \le c(R)\int_{\chIR^n}|\nabla u|^2w_\delta\,dx
\end{equation}
for every $R>1$ and every $u\in C_c^\infty(\chIR^n\setminus B_R)$.
\end{proposition}
\begin{proof}
Fix a nonzero $\eta\in C_c^\infty(\{1<|y|<2\})$ and define the annular dilations
\begin{equation}\label{ch09:ac:annular-dilation}
 u_R(x)=R^{\delta+1-n/2}\eta(x/R).
\end{equation}
Then $\spt u_R\subset\{R<|x|<2R\}$, so each $u_R$ is an admissible competitor.  Its gradient is
\begin{equation}\label{ch09:ac:annular-dilation-gradient}
 \nabla u_R(x)=R^{\delta-n/2}(\nabla\eta)(x/R).
\end{equation}
The change of variables $x=Ry$ therefore gives
\begin{align}
 \int|\nabla u_R|^2w_\delta\,dx
 &=R^{2\delta-n}\int|\nabla\eta(y)|^2
 (1+R^2|y|^2)^{-\delta}R^n\,dy\notag\\
 &=R^{2\delta}\int|\nabla\eta(y)|^2
 (1+R^2|y|^2)^{-\delta}\,dy\notag\\
 &\longrightarrow\int|\nabla\eta(y)|^2|y|^{-2\delta}\,dy>0.
 \label{ch09:ac:annular-gradient-limit}
\end{align}
The limit follows from dominated convergence because $1<|y|<2$ on $\spt\eta$.  For the left side of \eqref{ch09:ac:no-gradient-tail-inequality}, the same substitution gives
\begin{align}
 \int u_R^2w_{\delta+1}\,dx
 &=R^{2\delta+2-n}\int\eta(y)^2
 (1+R^2|y|^2)^{-\delta-1}R^n\,dy\notag\\
 &\longrightarrow\int\eta(y)^2|y|^{-2\delta-2}\,dy>0.
 \label{ch09:ac:annular-L2-limit}
\end{align}
Both limiting integrals are finite and positive.  Consequently,
\begin{equation}\label{ch09:ac:annular-ratio-limit}
 \frac{\int u_R^2w_{\delta+1}\,dx}
 {\int|\nabla u_R|^2w_\delta\,dx}
 \longrightarrow
 \frac{\int\eta^2|y|^{-2\delta-2}\,dy}
 {\int|\nabla\eta|^2|y|^{-2\delta}\,dy}>0.
\end{equation}
If \eqref{ch09:ac:no-gradient-tail-inequality} held, this ratio would be at most $c(R)$, contradicting $c(R)\to0$.
\end{proof}

\begin{remark}
The exterior factor in Proposition \ref{ch09:ac:varifold-compact} comes from the full source norm, including $\int u^2w_{\delta_0}$.  Proposition \ref{ch09:ac:no-gradient-tail} instead rules out an improvement using only the gradient norm.  The two estimates therefore have different analytic mechanisms.
\end{remark}

\paragraph{Michael--Simon--Allard input.}
For a smooth $n$-dimensional hypersurface $M\subset\chIR^{n+1}$ with $n\ge2$, put $p_*=n/(n-1)$.  The hypersurface Michael--Simon--Allard inequality \cite[Theorem~1.1]{ch06:CabreMiraglio2022} gives, for every $u\in C_c^1(M)$,
\begin{equation}\label{ch09:ac:MS-L1}
 \left(\int_M|u|^{p_*}\,d\mu\right)^{1/p_*}
 \le C(n)\int_M(|\nabla u|+|H u|)\,d\mu.
\end{equation}
For minimal $M$, applying this estimate to $u^2$ and using Cauchy--Schwarz gives
\begin{equation}\label{ch09:ac:MS-L2}
 \left(\int_M|u|^{2p_*}\,d\mu\right)^{1/p_*}
 \le C(n)\left(\int_Mu^2\,d\mu\right)^{1/2}
 \left(\int_M|\nabla u|^2\,d\mu\right)^{1/2}.
\end{equation}
In the weighted application below, the test function is $q_\delta u$, and its zero-order integral is denoted by
\begin{equation}\label{ch09:ac:weighted-Z}
 Z_\delta(u)=\int u^2w_\delta\,d\mu.
\end{equation}

\begin{theorem}\label{ch09:ac:weighted-MS-corrected}
Let $M^n$ be a smooth minimal hypersurface in $\chIR^{n+1}$ with $n\ge2$, $p_*=n/(n-1)$, and $\delta>0$.  For $u\in C_c^1(M)$, define
\begin{align}
 Z_\delta(u)&=\int_Mu^2w_\delta\,d\mu,\label{ch09:ac:MS-Z}\\
 G_\delta(u)&=\int_M|\nabla u|^2w_\delta\,d\mu,\label{ch09:ac:MS-G}\\
 H_\delta(u)&=\int_Mu^2(1+d^2)^{-1}w_\delta\,d\mu.\label{ch09:ac:MS-H}
\end{align}
Then
\begin{equation}\label{ch09:ac:weighted-MS-product}
 \left(\int_M(|u|^2w_\delta)^{p_*}\,d\mu\right)^{1/p_*}
 \le C(n,\delta)Z_\delta(u)^{1/2}
 \left(G_\delta(u)+H_\delta(u)\right)^{1/2}.
\end{equation}
In particular,
\begin{equation}\label{ch09:ac:weighted-MS-sum}
 \left(\int_M(|u|^2w_\delta)^{p_*}\,d\mu\right)^{1/p_*}
 \le C(n,\delta)(Z_\delta+G_\delta+H_\delta).
\end{equation}
If $M$ is complete noncompact and $\delta<n/2-1$, Theorem \ref{ch09:ac:weighted-Hardy} further gives
\begin{equation}\label{ch09:ac:weighted-MS-subcritical}
 \left(\int_M(|u|^2w_\delta)^{p_*}\,d\mu\right)^{1/p_*}
 \le C(n,\delta)Z_\delta(u)^{1/2}G_\delta(u)^{1/2}.
\end{equation}
\end{theorem}

\begin{proof}
We apply the unweighted inequality directly to the weighted function; no annular decomposition is needed.  Put
\begin{equation}\label{ch09:ac:MS-direct-test}
 v=q_\delta u,\qquad q_\delta=w_\delta^{1/2}=(1+d^2)^{-\delta/2}.
\end{equation}
Since $u$ has compact support and $q_\delta$ is smooth, $v\in C_c^1(M)$.  The product rule and the definition of $q_\delta$ give
\begin{align}
 \nabla v&=q_\delta\nabla u+u\nabla q_\delta,\label{ch09:ac:MS-direct-product}\\
 |\nabla q_\delta|^2
 &=\delta^2\frac{d^2}{(1+d^2)^2}w_\delta|\nabla d|^2
 \le\delta^2(1+d^2)^{-1}w_\delta.\label{ch09:ac:MS-direct-weight-gradient}
\end{align}
Consequently,
\begin{align}
 |\nabla v|^2
 &\le2w_\delta|\nabla u|^2+2u^2|\nabla q_\delta|^2\notag\\
 &\le2w_\delta|\nabla u|^2+2\delta^2u^2(1+d^2)^{-1}w_\delta,
 \label{ch09:ac:MS-direct-gradient-bound}
\end{align}
and therefore
\begin{equation}\label{ch09:ac:MS-direct-GH}
 \int_M|\nabla v|^2\,d\mu\le2(1+\delta^2)(G_\delta(u)+H_\delta(u)).
\end{equation}
Also, $|v|^2=u^2w_\delta$ and $|v|^{2p_*}=(|u|^2w_\delta)^{p_*}$.  Applying \eqref{ch09:ac:MS-L2} to $v$ yields
\begin{align}
 \left(\int_M(|u|^2w_\delta)^{p_*}\,d\mu\right)^{1/p_*}
 &=\left(\int_M|v|^{2p_*}\,d\mu\right)^{1/p_*}\notag\\
 &\le C(n)Z_\delta(u)^{1/2}
 \left(\int_M|\nabla v|^2\,d\mu\right)^{1/2}\notag\\
 &\le\sqrt{2(1+\delta^2)}\,C(n)Z_\delta(u)^{1/2}
 (G_\delta(u)+H_\delta(u))^{1/2}.
 \label{ch09:ac:MS-direct-conclusion}
\end{align}
This proves \eqref{ch09:ac:weighted-MS-product}.  The inequality $ab\le(a^2+b^2)/2$ applied to the two square-root factors gives \eqref{ch09:ac:weighted-MS-sum}.  Finally, when $M$ is complete noncompact and $\delta<n/2-1$, Theorem \ref{ch09:ac:weighted-Hardy} gives
\begin{equation}\label{ch09:ac:MS-direct-Hardy}
 H_\delta(u)\le C(n,\delta)G_\delta(u).
\end{equation}
Substituting this estimate into \eqref{ch09:ac:MS-direct-conclusion} proves \eqref{ch09:ac:weighted-MS-subcritical} without discarding $Z_\delta$.
\end{proof}

\begin{remark}\label{ch09:ac:MS-correction-explanation}
The weighted target is $(|u|^2w_\delta)^{p_*}$, which is exactly $|q_\delta u|^{2p_*}$.  This identity explains why the direct test \eqref{ch09:ac:MS-direct-test} preserves the full power of the weight.  Localizing a norm with only one power of $w_\delta$ in the integrand would instead produce an annular factor $\lambda_k^{1/p_*}$ rather than $\lambda_k$, and $\lambda_k^{1/p_*}\le\lambda_k$ is false for $0<\lambda_k<1$.  More generally, for a partition $\{A_k\}$ and $p_*>1$, the quantity $\sum_k\|f\|_{L^{p_*}(A_k)}$ need not bound $\|f\|_{L^{p_*}}$: taking $f=1$ on $N$ equal disjoint sets of measure one gives $N$ on one side and $N^{1/p_*}$ on the other.  The direct weighted test avoids this obstruction and retains the full zero-order quantity $Z_\delta$.
\end{remark}

\subsection{Weighted Layered Densities and Double-Layer Cutoff}

\begin{definition}\label{ch09:ac:layered-density}
For a Radon measure $\mu$ on $\chIR^{n+1}$, $o\in\chIR^{n+1}$, and $0<\delta<n/2$, define
\begin{align}
 D_{\mathrm{in},\delta}(R)&=R^{-n}\int_{B_R(o)}w_\delta\,d\mu,\label{ch09:ac:Din}\\
 D_{\mathrm{out},\delta}(R)&=R^{-(n-2\delta)}\int_{B_R(o)}w_\delta\,d\mu,\label{ch09:ac:Dout}\\
 \Theta_\delta(\mu,o)&=\sup_{R>0}\max\{D_{\mathrm{in},\delta}(R),D_{\mathrm{out},\delta}(R)\}.\label{ch09:ac:Theta}
\end{align}
\end{definition}

\begin{theorem}\label{ch09:ac:density-equivalence}
For every Radon measure $\mu$ and $0<\delta<n/2$,
\begin{equation}\label{ch09:ac:density-equivalence-statement}
 \Theta_\delta(\mu,o)<\infty
 \quad\Longleftrightarrow\quad
 \mu(B_R(o))\le\Lambda R^n\quad(R>0)
\end{equation}
for some finite $\Lambda$.  If $\Theta=\Theta_\delta(\mu,o)<\infty$, then
\begin{equation}\label{ch09:ac:Theta-to-EVG}
 \mu(B_R(o))\le2^\delta\Theta R^n.
\end{equation}
Conversely, $\mu(B_R(o))\le\Lambda R^n$ implies
\begin{equation}\label{ch09:ac:EVG-to-Theta}
 \Theta_\delta(\mu,o)
 \le\left(1+\frac{2\delta}{n+2}+\frac{2\delta}{n-2\delta}\right)\Lambda.
\end{equation}
\end{theorem}
\begin{remarkstar}
The framework of weighted integral estimates for stable minimal hypersurfaces \cite{zeng:ch06} complements endpoint rectifiable-set density and multiplicity analysis: the former supplies its own geometric or variational input, while the present argument uses that input only at the level of background and method comparison.
\end{remarkstar}

\begin{proof}
Translate $o$ to zero.  Since $w_\delta\ge(1+R^2)^{-\delta}$ on $B_R$, for $R\le1$ we use the inner density and for $R\ge1$ the outer density:
\begin{align}
 \mu(B_R)&\le(1+R^2)^\delta R^nD_{\mathrm{in},\delta}(R)
 \le2^\delta\Theta R^n\quad(R\le1),\label{ch09:ac:mass-small}\\
 \mu(B_R)&\le(1+R^2)^\delta R^{n-2\delta}D_{\mathrm{out},\delta}(R)
 \le2^\delta\Theta R^n\quad(R\ge1).\label{ch09:ac:mass-large}
\end{align}
For the converse, let $0\le t<R$.
\begin{equation}\label{ch09:eq:radial-primitive}
 (1+t^2)^{-\delta}=(1+R^2)^{-\delta}+2\delta\int_t^Rr(1+r^2)^{-\delta-1}\,dr.
\end{equation}
Substituting $t=d(x)$, integrating over $B_R$, and applying Tonelli's theorem gives
\begin{equation}\label{ch09:ac:radial-distribution}
 \int_{B_R}w_\delta\,d\mu=(1+R^2)^{-\delta}\mu(B_R)
 +2\delta\int_0^Rr(1+r^2)^{-\delta-1}\mu(B_r)\,dr.
\end{equation}
No absolute continuity of $r\mapsto\mu(B_r)$ is required.
Substituting $\mu(B_r)\le\Lambda r^n$, splitting the integral at $r=1$, and using
\begin{align}
 2\delta\int_0^1r^{n+1}\,dr&=\frac{2\delta}{n+2},\label{ch09:ac:density-near-zero}\\
 2\delta\int_1^Rr^{n-2\delta-1}\,dr
 &\le\frac{2\delta}{n-2\delta}R^{n-2\delta},\label{ch09:ac:density-far}
\end{align}
gives \eqref{ch09:ac:EVG-to-Theta} for $R\ge1$.  For $R<1$, both normalized integrals are bounded directly by
\begin{equation}\label{ch09:ac:density-small-R-converse}
 R^{-n}\int_{B_R}w_\delta\,d\mu\le\Lambda,
 \qquad
 R^{-(n-2\delta)}\int_{B_R}w_\delta\,d\mu
 \le\Lambda R^{2\delta}\le\Lambda.
\end{equation}
Thus the stated constant controls both densities at every scale.
\end{proof}

\begin{proposition}\label{ch09:detail:dyadic}
On dyadic annuli, Euclidean volume growth yields exponential weighted-mass bounds in every parameter regime. The subcritical partial sums have geometric-series growth, and this order is sharp on planes.
\end{proposition}
\begin{proof}
The explicit radial integrals in the main text have useful dyadic counterparts.  They make the convergence conditions transparent and provide another independent check of the critical exponents.

Fix $o=0$ and define
\begin{equation}\label{ch09:eq:dyadic-annuli-final}
 A_k=\{x:2^k\le d(x)<2^{k+1}\},\qquad k\ge0.
\end{equation}
On $A_k$, $1+d^2\ge2^{2k}$, hence $w_\delta\le2^{-2\delta k}$.  Write $\mu\in\EVG(\Lambda)$ when $\mu(B_R(o))\le\Lambda R^n$ for every $R>0$.  If $\mu\in\EVG(\Lambda)$, then
\begin{equation}\label{ch09:eq:dyadic-mass-final}
 \mu(A_k)\le\mu(B_{2^{k+1}})\le2^n\Lambda2^{nk}.
\end{equation}
Consequently,
\begin{equation}\label{ch09:eq:dyadic-weighted-basic}
 \int_{A_k}w_\delta\chIdd\mu
 \le2^n\Lambda2^{(n-2\delta)k}.
\end{equation}
This single estimate displays all three parameter regimes.

For a function $u$ satisfying $|u|\le U_k$ on $A_k$, the same argument gives
\begin{equation}\label{ch09:eq:dyadic-function-basic}
 \int_{A_k}u^2w_\delta\chIdd\mu
 \le2^n\Lambda U_k^2 2^{(n-2\delta)k}.
\end{equation}
The estimates are measure-theoretic and require neither smoothness nor stability.

If $0<\delta<n/2$, put $p=n-2\delta>0$.  Summing \eqref{ch09:eq:dyadic-weighted-basic} gives
\begin{align}
 \int_{B_{2^K}\setminus B_1}w_\delta\chIdd\mu
 &\le2^n\Lambda\sum_{k=0}^{K-1}2^{pk}\notag\\
 &=2^n\Lambda\frac{2^{pK}-1}{2^p-1}.
 \label{ch09:eq:dyadic-subcritical-sum}
\end{align}
Thus the weighted mass in $B_{2^K}$ grows at most like a constant times $2^{pK}$, in agreement with Theorem \ref{ch09:ac:density-equivalence}.  The central ball contributes at most $\Lambda$, so no differentiability of the distribution function is needed.

For a plane through the origin, the order is sharp.  On $A_k$,
\begin{equation}\label{ch09:eq:dyadic-plane-weight-lower}
 w_\delta\ge(1+2^{2k+2})^{-\delta}
 \ge2^{-\delta}2^{-2\delta(k+1)},
\end{equation}
while
\begin{equation}\label{ch09:eq:dyadic-plane-annulus-volume}
 \HH^n(P\cap A_k)=\omega_n(2^{n(k+1)}-2^{nk})
 =\omega_n(2^n-1)2^{nk}.
\end{equation}
Therefore the annular weighted mass is bounded below by a positive constant times $2^{(n-2\delta)k}$.  The geometric-series estimate cannot be improved to a lower power for all measures in the class.
\end{proof}

\begin{proposition}\label{ch09:ac:basepoint}
Let $V$ be a stationary integral $n$-varifold, let $\mu=\|V\|$, and let $0<\delta<n/2$.  If $\Theta_\delta(\mu,o)<\infty$, then $\Theta_\delta(\mu,o')<\infty$ for every $o'\in\chIR^{n+1}$.  More precisely, if $\mu(B_R(o))\le\Lambda R^n$ for all $R>0$ and $D=|o-o'|$, then
\begin{equation}\label{ch09:ac:basepoint-shifted-growth}
 \mu(B_r(o'))\le2^n\Lambda r^n\qquad(r>0).
\end{equation}
\end{proposition}
\begin{proof}
The classical monotonicity formula for a stationary varifold says that $r^{-n}\mu(B_r(o'))$ is nondecreasing, whether or not $o'$ belongs to the support.  Therefore
\begin{align}
 \frac{\mu(B_r(o'))}{r^n}
 &\le\frac{\mu(B_{r+D}(o'))}{(r+D)^n}\notag\\
 &\le\frac{\mu(B_{r+2D}(o))}{(r+D)^n}\notag\\
 &\le\Lambda\left(\frac{r+2D}{r+D}\right)^n
 \le2^n\Lambda.
 \label{ch09:ac:basepoint-monotonicity-shift}
\end{align}
The second line uses $|x-o|\le|x-o'|+D$, and the last uses $r+2D\le2(r+D)$.  This proves \eqref{ch09:ac:basepoint-shifted-growth}.  Applying Theorem \ref{ch09:ac:density-equivalence} at $o'$ gives the weighted conclusion.
\end{proof}

\begin{remark}\label{ch09:ac:basepoint-atom}
A point mass at $o'\ne o$ satisfies a centered estimate $\mu(B_R(o))\le\Lambda R^n$ for some $\Lambda$, but $\mu(B_r(o'))/r^n=r^{-n}$ blows up as $r\downarrow0$.  Thus the base-point assertion for every scale is not valid for an arbitrary Radon measure.  Large-scale growth alone is base-point independent; monotonicity is what controls the new small-scale ratios.
\end{remark}

\begin{proposition}\label{ch09:ac:weighted-first-variation}
For a stationary integral $n$-varifold $V$, let $y=x-o$, $r=|y|$, and $X=\chi(r)w_\delta(r)y$ with an even $\chi\in C_c^\infty(\chIR)$.  Then
\begin{equation}\label{ch09:ac:weighted-divergence}
 \operatorname{div}_SX
 =n\chi w_\delta+(\chi'w_\delta+\chi w_\delta')\frac{|y^T|^2}{r},
\end{equation}
and stationarity gives
\begin{equation}\label{ch09:ac:weighted-first-variation-identity}
 0=\int\left[n\chi w_\delta+(\chi'w_\delta+\chi w_\delta')\frac{|y^T|^2}{r}\right]dV(x,S).
\end{equation}
In particular, the weight correction is nonpositive because $w_\delta'=-2\delta r(1+r^2)^{-\delta-1}\le0$.
\end{proposition}

\begin{proof}
Because $\chi$ and $w_\delta$ are smooth even functions of $r$, $X$ is a compactly supported $C^1$ ambient vector field, including at $r=0$.  Differentiating $X$ in a tangent direction $v$ gives
\begin{equation}\label{ch09:ac:directional-weighted-X}
 D_vX=(\chi'w_\delta+\chi w_\delta')\langle\nabla r,v\rangle y+\chi w_\delta v.
\end{equation}
Summing over an orthonormal basis of $S$ and using $\langle\nabla_Sr,y\rangle=|y^T|^2/r$ gives \eqref{ch09:ac:weighted-divergence}.
\end{proof}

\begin{corollary}\label{ch09:detail:blowdown}
For a stationary integral varifold, the classical monotonicity identity with the normal-projection correction holds. Under Euclidean volume growth, the normalized mass ratio has a finite limit at infinity.
\end{corollary}
\begin{proof}
We now derive the standard unweighted monotonicity formula used for base points and scaling.

Let $V$ be stationary, $y=x-o$, $r=|y|$, and let $y^T=P_Sy$, $y^\perp=y-y^T$ for a tangent plane $S$.  Setting $\delta=0$ in Proposition \ref{ch09:ac:weighted-first-variation} gives
\begin{equation}\label{ch09:ac4:classical-radial}
 0=\int\left(n\chi+\chi'\frac{|y^T|^2}{r}\right)\,dV(x,S).
\end{equation}
Since $|y^T|^2=r^2-|y^\perp|^2$, this becomes
\begin{equation}\label{ch09:ac4:monotonicity-signed}
 -n\int\chi\,dV-\int\chi'r\,dV
 =-\int\chi'\frac{|y^\perp|^2}{r}\,dV(x,S).
\end{equation}
For $\rho>0$ and $0<\varepsilon<1$, choose the Lipschitz function
\begin{equation}\label{ch09:ac4:radial-cutoff}
 \chi_\varepsilon(r)=
 \begin{cases}
 1,&0\le r\le\rho,\\
 (\rho+\varepsilon-r)/\varepsilon,&\rho<r<\rho+\varepsilon,\\
 0,&r\ge\rho+\varepsilon.
 \end{cases}
\end{equation}
Smooth approximations justify its use in \eqref{ch09:ac4:monotonicity-signed}.  Define $\mu(\rho)=\|V\|(B_\rho(o))$.  At Lebesgue points of the distribution measures, and away from their atomic radii,
\begin{align}
 -n\int\chi_\varepsilon\,dV&\longrightarrow-n\mu(\rho),\label{ch09:ac4:monotonicity-term1}\\
 -\int\chi_\varepsilon'r\,dV
 =\frac1\varepsilon\int_{\rho<r<\rho+\varepsilon}r\,dV
 &\longrightarrow\rho\mu'(\rho),\label{ch09:ac4:monotonicity-term2}\\
 -\int\chi_\varepsilon'\frac{|y^\perp|^2}{r}\,dV
 &\longrightarrow\frac{d}{d\rho}\int_{B_\rho(o)}
 \frac{|y^\perp|^2}{r}\,dV(x,S).
 \label{ch09:ac4:monotonicity-term3}
\end{align}
Dividing the resulting identity by $\rho^{n+1}$ and recognizing the two distribution derivatives gives
\begin{equation}\label{ch09:ac4:monotonicity-derivative}
 \frac{d}{d\rho}\left(\rho^{-n}\mu(\rho)\right)
 =\frac{d}{d\rho}\int_{B_\rho(o)}
 \frac{|y^\perp|^2}{r^{n+2}}\,dV(x,S)
\end{equation}
for almost every $\rho$.  Integration over $0<s<r$ yields the classical formula
\begin{equation}\label{ch09:ac4:monotonicity-integrated}
 r^{-n}\mu(r)-s^{-n}\mu(s)
 =\int_{B_r(o)\setminus B_s(o)}
 \frac{|y^\perp|^2}{|y|^{n+2}}\,dV(x,S).
\end{equation}
The integrand is nonnegative, so $\rho^{-n}\mu(\rho)$ is nondecreasing.  On a plane through $o$, $y^\perp=0$ and the ratio is constant.  On a plane not through $o$, the correction is generally positive, in agreement with the small-ball ratio starting at zero.

If $\mu(B_R(o))\le\Lambda R^n$, the monotone ratio is bounded above by $\Lambda$.  Hence
\begin{equation}\label{ch09:ac4:density-infinity}
 D_\infty:=\lim_{\rho\to\infty}\rho^{-n}\mu(\rho)
\end{equation}
exists and is finite by the classical unweighted monotonicity formula.
\end{proof}

\subsection{Scaling of mass and weights}\label{ch09:ac:scaling-subsection}
For $R>0$, define the dilation and dilated varifold by
\begin{equation}\label{ch09:ac:dilation-definition}
 \eta_R(x)=R^{-1}(x-o),\qquad V_R=(\eta_R)_\#V,
 \qquad \mu_R=\|V_R\|.
\end{equation}
For every fixed $\rho>0$, the mass scales according to
\begin{equation}\label{ch09:ac:dilation-mass}
 \mu_R(B_\rho(0))=R^{-n}\mu(B_{R\rho}(o)).
\end{equation}
If $\mu(B_r(o))\le\Lambda r^n$, then
\begin{equation}\label{ch09:ac:dilation-uniform-mass}
 \mu_R(B_\rho(0))\le\Lambda\rho^n,
\end{equation}
so one volume-growth constant works at every scale.  This is the mass input for local blow-up and blow-down compactness.

The weight itself is not scale invariant.  Indeed,
\begin{equation}\label{ch09:ac:weight-scaling}
 w_\delta(o+Ry)=(1+R^2|y|^2)^{-\delta},
\end{equation}
and consequently, for fixed $y\ne0$,
\begin{equation}\label{ch09:ac:weight-scaling-limits}
 w_\delta(o+Ry)\sim R^{-2\delta}|y|^{-2\delta}\quad(R\to\infty),
 \qquad w_\delta(o+Ry)\to1\quad(R\to0).
\end{equation}
The two limits exhibit different normalizations.  A weighted first-variation identity consequently retains the explicit correction computed in Proposition \ref{ch09:ac:weighted-first-variation}.

For an explicit comparison between base points, set $d_o(x)=|x-o|$ and $d_{o'}(x)=|x-o'|$.  Since $d_{o'}\le d_o+D$,
\begin{equation}\label{ch09:ac:weight-basepoint-algebra}
 1+d_{o'}^2\le2(1+D^2)(1+d_o^2).
\end{equation}
Raising this inequality to the power $-\delta$ gives
\begin{equation}\label{ch09:ac:weight-basepoint-lower}
 (1+d_{o'}^2)^{-\delta}\ge[2(1+D^2)]^{-\delta}(1+d_o^2)^{-\delta}.
\end{equation}
Reversing the roles of $o$ and $o'$ gives the opposite comparison.  Thus the weights are comparable at fixed base points, while Proposition \ref{ch09:ac:basepoint} supplies the stronger all-scale measure-theoretic statement needed by this paper.

\begin{proposition}\label{ch09:ac:cone-density-exact}
Let $\mu$ be the weight measure of an $n$-dimensional homogeneous cone with vertex $o$ and $\mu(B_R)=c_CR^n$, put $c_\Sigma=nc_C$, and let $0<\delta<n/2$.  Then
\begin{align}
 D_{\mathrm{in},\delta}(R)
 &=c_\Sigma\int_0^1(1+R^2u^2)^{-\delta}u^{n-1}\,du,\label{ch09:ac:cone-Din-integral}\\
 D_{\mathrm{out},\delta}(R)
 &=c_\Sigma\int_0^1(R^{-2}+u^2)^{-\delta}u^{n-1}\,du.\label{ch09:ac:cone-Dout-integral}
\end{align}
The inner density is nonincreasing, the outer density is nondecreasing, and
\begin{equation}\label{ch09:ac:cone-global-density}
 \Theta_\delta(\mu,o)=\frac{c_\Sigma}{n-2\delta}.
\end{equation}
For a multiplicity-one plane through $o$, $c_\Sigma=n\omega_n$.
\end{proposition}

\begin{proof}
Homogeneity gives $\int_{B_R}w_\delta\,d\mu=c_\Sigma\int_0^Rw_\delta(r)r^{n-1}\,dr$.  The substitution $r=Ru$ yields both formulas.  Their monotonicity follows pointwise in the integrands.  The supremum is the larger of the inner limit $c_\Sigma/n$ at zero and the outer limit $c_\Sigma/(n-2\delta)$ at infinity.
\end{proof}

\begin{proposition}\label{ch09:ac:cone-density-small-scale}
Under the hypotheses of Proposition \ref{ch09:ac:cone-density-exact}, the small-scale expansions
\begin{align}
 D_{\mathrm{in},\delta}(R)
 &=c_\Sigma\left(\frac1n-\frac{\delta R^2}{n+2}+O(R^4)\right),
 \label{ch09:ac:cone-Din-small-scale}\\
 D_{\mathrm{out},\delta}(R)
 &=c_\Sigma R^{2\delta}\left(\frac1n-\frac{\delta R^2}{n+2}+O(R^4)\right)
 \label{ch09:ac:cone-Dout-small-scale}
\end{align}
hold as $R\downarrow0$.  In particular,
\begin{equation}\label{ch09:ac:cone-small-scale-limits}
 \lim_{R\downarrow0}D_{\mathrm{in},\delta}(R)=\frac{c_\Sigma}{n},
 \qquad
 \lim_{R\downarrow0}R^{-2\delta}D_{\mathrm{out},\delta}(R)=\frac{c_\Sigma}{n}.
\end{equation}
\end{proposition}

\begin{proof}
For $0<R\le1$ and $0\le u\le1$, Taylor expansion with a uniform remainder gives
\begin{equation}\label{ch09:ac:cone-Taylor-weight}
 (1+R^2u^2)^{-\delta}=1-\delta R^2u^2+O(R^4u^4).
\end{equation}
Substitution into \eqref{ch09:ac:cone-Din-integral} and the identities
\begin{equation}\label{ch09:ac:cone-Taylor-moments}
 \int_0^1u^{n-1}\,du=\frac1n,
 \qquad
 \int_0^1u^{n+1}\,du=\frac1{n+2}
\end{equation}
prove \eqref{ch09:ac:cone-Din-small-scale}.  For the outer density, \eqref{ch09:ac:cone-Dout-integral} can be rewritten as
\begin{equation}\label{ch09:ac:cone-Dout-rescaled-small}
 D_{\mathrm{out},\delta}(R)
 =c_\Sigma R^{2\delta}\int_0^1(1+R^2u^2)^{-\delta}u^{n-1}\,du,
\end{equation}
so the same expansion proves \eqref{ch09:ac:cone-Dout-small-scale}.  The limits in \eqref{ch09:ac:cone-small-scale-limits} follow immediately.
\end{proof}
\begin{remark}
For a multiplicity-one plane through $o$, $c_\Sigma=n\omega_n$.  Hence $D_{\mathrm{in},\delta}(R)\to\omega_n$, whereas $D_{\mathrm{out},\delta}(R)\sim\omega_nR^{2\delta}$ as $R\downarrow0$.  The inner normalization therefore retains the planar value at zero, while the outer normalization is adapted to large scales.
\end{remark}

\begin{corollary}\label{ch09:ac:plane-Allard-small-scale}
For a multiplicity-one plane through $o$ and $0<\delta<n/2$,
\begin{equation}\label{ch09:ac:plane-Allard-small-scale-expansion}
 \frac{(1+R^2)^\delta}{\omega_n}D_{\mathrm{in},\delta}(R)
 =1+\frac{2\delta}{n+2}R^2+O(R^4)
 \qquad(R\downarrow0).
\end{equation}
In particular, the normalized inner-density upper bound tends to the exact planar mass ratio $1$ as $R\downarrow0$.
\end{corollary}
\begin{proof}
For a plane, \eqref{ch09:ac:cone-Din-small-scale} reads
\begin{equation}\label{ch09:ac:plane-Din-small-scale-proof}
 D_{\mathrm{in},\delta}(R)
 =\omega_n\left(1-\frac{\delta n}{n+2}R^2+O(R^4)\right).
\end{equation}
Combining this with $(1+R^2)^\delta=1+\delta R^2+O(R^4)$ gives
\begin{equation}\label{ch09:ac:plane-Allard-coefficient-proof}
 \delta\left(1-\frac n{n+2}\right)=\frac{2\delta}{n+2},
\end{equation}
which is the coefficient in \eqref{ch09:ac:plane-Allard-small-scale-expansion}.
\end{proof}

\begin{proposition}\label{ch09:ac:critical-log}
If $\mu(B_R)\le\Lambda R^n$ and $\delta=n/2$, then
\begin{equation}\label{ch09:ac:critical-log-bound}
 \int_{B_R}w_{n/2}\,d\mu
 \le\Lambda\left(1+\frac n{n+2}+n\log R\right),\qquad R\ge1.
\end{equation}
For a plane through $o$, the weighted integral is $n\omega_n(\log R+O(1))$.  Hence the critical outer density requires a logarithmic normalization and cannot be identified with the subcritical $\Theta_\delta$.
\end{proposition}

\begin{proof}
Use \eqref{ch09:ac:radial-distribution} with $\delta=n/2$.  The boundary and central terms are bounded, while the far integral is bounded by $n\Lambda\int_1^Rr^{-1}\,dr=n\Lambda\log R$.
\end{proof}

\begin{definition}\label{ch09:ac:double-layer-definition}
For $R>0$, $\gamma>1$, and $R^{\gamma-1}>2$, set
\begin{equation}\label{ch09:ac:L}
 L=\log\frac{R^\gamma}{2R}>0
\end{equation}
and
\begin{equation}\label{ch09:ac:Psi}
 \Psi_{R,\gamma}(x)=
 \begin{cases}
 1,&d(x)\le R,\\
 (3R-d(x))/(2R),&R<d(x)\le2R,\\
 (2L)^{-1}\log(R^\gamma/d(x)),&2R<d(x)\le R^\gamma,\\
 0,&d(x)>R^\gamma.
 \end{cases}
\end{equation}
\end{definition}

\begin{lemma}\label{ch09:ac:cutoff-gradient}
The function $\Psi_{R,\gamma}$ is continuous and compactly supported Lipschitz.  Away from the interfaces,
\begin{equation}\label{ch09:ac:cutoff-gradient-values}
 |\nabla\Psi_{R,\gamma}|=
 \begin{cases}
 (2R)^{-1},&R<d<2R,\\
 (2dL)^{-1},&2R<d<R^\gamma,\\
 0,&\text{otherwise}.
 \end{cases}
\end{equation}
The inner and outer gradient supports are disjoint.
\end{lemma}

\begin{proof}
At $d=R$, the first two branches equal one; at $d=2R$, both transition branches equal one-half; at $d=R^\gamma$, the logarithm vanishes.  The gradient formulas follow by direct differentiation.
\end{proof}

\begin{remark}
The condition $R^{\gamma-1}>2$ is not redundant.  If $R=4$ and $\gamma=3/2$, then
\begin{equation}\label{ch09:eq:degenerate-cutoff-example}
 R^{\gamma-1}=2,\qquad R^\gamma=8=2R,\qquad L=0.
\end{equation}
The outer annulus degenerates and the logarithmic formula is undefined.  If $R=5$ and $\gamma=3/2$, however,
\begin{equation}\label{ch09:eq:valid-cutoff-example}
 R^{\gamma-1}=\sqrt5>2,
 \qquad L=\log\frac{5\sqrt5}{10}=\log\frac{\sqrt5}{2}>0,
\end{equation}
so the cutoff is well-defined.  At $d=2R=10$, both transition formulas give $1/2$, and the outer gradient has magnitude $(2dL)^{-1}$.

For fixed $\gamma>1$ and $R\to\infty$, $L/((\gamma-1)\log R)\to1$.  If $\gamma$ is allowed to vary, this asymptotic need not be uniform; the parameter restriction must be checked before using any uniform-in-$\gamma$ statement.
\end{remark}

\begin{proposition}\label{ch09:ac:cutoff-energy}
For a smooth hypersurface $M$ and a smooth function $u$, define
\begin{equation}\label{ch09:ac:C-energy}
 \mathcal C_{R,\gamma}(u)=\int_Mu^2w_\delta|\nabla_M\Psi_{R,\gamma}|^2\,d\mu.
\end{equation}
Then $\mathcal C_{R,\gamma}=\mathcal C_{\mathrm{in}}+\mathcal C_{\mathrm{out}}$, where
\begin{align}
 \mathcal C_{\mathrm{in}}
 &=\frac1{4R^2}\int_{R<d<2R}u^2w_\delta|\nabla_Md|^2\,d\mu,\label{ch09:ac:Cin-exact}\\
 \mathcal C_{\mathrm{out}}
 &=\frac1{4L^2}\int_{2R<d<R^\gamma}u^2w_\delta d^{-2}|\nabla_Md|^2\,d\mu.\label{ch09:ac:Cout-exact}
\end{align}
The weight-gradient term in a weighted stability test is separate and cannot be assigned to either annulus.
\end{proposition}

\begin{proof}
This follows immediately from Lemma \ref{ch09:ac:cutoff-gradient}.
\end{proof}

\begin{proposition}\label{ch09:ac:weighted-stability}
Let $M$ be a smooth properly immersed two-sided stable minimal hypersurface and let $q_\delta=w_\delta^{1/2}$.  For a smooth function $u$, set $\Psi=\Psi_{R,\gamma}$ and define
\begin{align}
 \mathcal G_{R,\gamma}(u)&=\int_Mw_\delta\Psi^2|\nabla_Mu|^2\,d\mu,\label{ch09:ac:weighted-G}\\
 \mathcal C_{R,\gamma}(u)&=\int_Mw_\delta u^2|\nabla_M\Psi|^2\,d\mu,\label{ch09:ac:weighted-C}\\
 \mathcal W_{R,\gamma}(u)&=\delta^2\int_Mw_\delta u^2\Psi^2\frac{d^2}{(1+d^2)^2}\,d\mu.\label{ch09:ac:weighted-W}
\end{align}
Then, for every $\varepsilon\in(0,1)$,
\begin{align}
 \int_M|A|^2u^2\Psi^2w_\delta\,d\mu
 \le{}&(1+2\varepsilon)\mathcal G_{R,\gamma}(u)\notag\\
 &+(2+\varepsilon^{-1})\mathcal C_{R,\gamma}(u)
 +(2+\varepsilon^{-1})\mathcal W_{R,\gamma}(u).
 \label{ch09:ac:weighted-stability-inequality}
\end{align}
\end{proposition}

\begin{proof}
Properness makes $M\cap\overline B_{R^\gamma}(o)$ compact, so $u\Psi q_\delta$ is compactly supported in $M$.

The stability inequality is the quadratic form of the area functional under normal variations.  We derive it directly from the induced metric in the present smooth Euclidean setting.

\label{ch09:detail:second-variation}
Let $M\subset\chIR^{n+1}$ be a smooth minimal hypersurface with unit normal $\nu$, and let $\varphi\in C_c^\infty(M)$.  Consider
\begin{equation}\label{ch09:eq:normal-variation}
 F_t(x)=F_0(x)+t\varphi(x)\nu(x),
\end{equation}
where $F_0$ is the inclusion.  Choose a local orthonormal tangent frame $e_1,\ldots,e_n$ and let $A$ be the shape operator defined by $D_e\nu=-Ae$.  Then
\begin{equation}\label{ch09:eq:normal-variation-differential}
 D F_t(e_i)=(I-t\varphi A)e_i+t\varphi_i\nu,
 \qquad \varphi_i=e_i(\varphi).
\end{equation}
Since $\nu$ is orthogonal to every tangent vector,
\begin{equation}\label{ch09:eq:variation-metric}
 g_{t,ij}
 =g_{ij}-2t\varphi A_{ij}
 +t^2\left(\varphi^2(A^2)_{ij}+\varphi_i\varphi_j\right).
\end{equation}
All computations below are on the fixed compact support of $\varphi$, so the remainder terms are uniform in $t$.

Write
\begin{equation}\label{ch09:eq:metric-BC}
 B=-2\varphi A,
 \qquad C=\varphi^2A^2+d\varphi\otimes d\varphi,
\end{equation}
so that $g_t=I+tB+t^2C$ in the chosen frame.  With $H=\operatorname{tr}A$ and $|A|^2=\operatorname{tr}(A^2)$,
\begin{align}
 \operatorname{tr}B&=-2\varphi H,\label{ch09:eq:trace-B}\\
 \operatorname{tr}C&=\varphi^2|A|^2+|\nabla\varphi|^2,\label{ch09:eq:trace-C}\\
 \operatorname{tr}(B^2)&=4\varphi^2|A|^2.\label{ch09:eq:trace-B2}
\end{align}

For a matrix $I+tB+t^2C$, the determinant expansion is
\begin{align}
 \det(I+tB+t^2C)
 ={}&1+t\operatorname{tr}B\notag\\
 &+t^2\left[\operatorname{tr}C+\frac12((\operatorname{tr}B)^2-\operatorname{tr}(B^2))\right]+O(t^3).
 \label{ch09:eq:determinant-expansion}
\end{align}
Substituting \eqref{ch09:eq:trace-B}--\eqref{ch09:eq:trace-B2} gives
\begin{align}
 \det g_t
 ={}&1-2t\varphi H\notag\\
 &+t^2\left(|\nabla\varphi|^2-\varphi^2|A|^2+2\varphi^2H^2\right)+O(t^3).
 \label{ch09:eq:metric-determinant-expanded}
\end{align}
Using $\sqrt{1+z}=1+z/2-z^2/8+O(z^3)$, the area density satisfies
\begin{align}
 J_t:=\sqrt{\det g_t}
 ={}&1-t\varphi H\notag\\
 &+\frac{t^2}{2}\left(|\nabla\varphi|^2-\varphi^2|A|^2+\varphi^2H^2\right)+O(t^3).
 \label{ch09:eq:area-density-second-order}
\end{align}
The first-order term gives the usual first variation
\begin{equation}\label{ch09:eq:first-variation-normal-derived}
 \left.\frac{d}{dt}\operatorname{Area}(F_t(M))\right|_{t=0}
 =-\int_MH\varphi\chIdd\mu.
\end{equation}
Thus minimality is $H=0$ for all compactly supported normal variations.

At a minimal hypersurface, the second-order term reduces to
\begin{equation}\label{ch09:eq:second-variation-derived}
 \left.\frac{d^2}{dt^2}\operatorname{Area}(F_t(M))\right|_{t=0}
 =\int_M(|\nabla\varphi|^2-|A|^2\varphi^2)\chIdd\mu.
\end{equation}
This is exactly the quadratic form $Q(\varphi,\varphi)$ in \eqref{ch09:eq:pre-second-variation}.  Stability means that this second derivative is nonnegative for every $\varphi\in C_c^\infty(M)$.

\label{ch09:detail:approximation}
Let $M$ be smooth and let $\varphi=u\Psi q_\delta$ be the test function used below.  Its support is contained in the compact set $M\cap\overline B_{R^\gamma}(o)$.  Choose a bounded smooth domain $\Omega\Subset M$ containing a neighborhood of this support.  On $\Omega$, $q_\delta$ and $w_\delta$ are smooth and bounded above and below by positive constants.

Mollification in local coordinate charts, with a fixed finite partition of unity, produces $\varphi_j\in C_c^\infty(\Omega)$ such that
\begin{equation}\label{ch09:eq:approx-H1}
 \varphi_j\to\varphi\quad\text{in }H^1(\Omega),
 \qquad
 \varphi_j\to\varphi\quad\text{uniformly}.
\end{equation}
Because $|A|$ is smooth on $M$ and $\overline\Omega$ is compact, $\sup_{\overline\Omega}|A|$ is finite.  Therefore
\begin{equation}\label{ch09:eq:approx-stability-left}
 \int_M|A|^2\varphi_j^2\chIdd\mu
 \longrightarrow\int_M|A|^2\varphi^2\chIdd\mu,
\end{equation}
while $H^1$ convergence gives
\begin{equation}\label{ch09:eq:approx-stability-right}
 \int_M|\nabla\varphi_j|^2\chIdd\mu
 \longrightarrow\int_M|\nabla\varphi|^2\chIdd\mu.
\end{equation}
Applying the smooth stability inequality to each $\varphi_j$ and passing to the limit yields the inequality for $\varphi$.

The weighted version follows by multiplying the local $H^1$ norms by the bounded weights.  This argument does not extend automatically across a singular set: on a general varifold one must additionally know that the singular set has the required Sobolev capacity and that $|A|^2$ is locally integrable on the support.  Those hypotheses enter only when approximation across a singular set is required.

On a hyperplane, $A=0$ and $H=0$, so
\begin{equation}\label{ch09:eq:plane-stability-derived}
 Q(\varphi,\varphi)=\int|\nabla\varphi|^2\chIdd x\ge0.
\end{equation}
Every hyperplane is therefore stable.  If a hyperplane has constant integer multiplicity $m$, both sides of the stability inequality are multiplied by $m$, and the inequality remains unchanged.  This gives a second-variational explanation of Example \ref{ch09:ex:double-plane}.

The same computation justifies the test-function class used in the weighted cutoff argument.  Once \eqref{ch09:eq:second-variation-derived} is known for smooth compactly supported $\varphi$, it extends to compactly supported Lipschitz $\varphi$ by the smooth approximation just given.  In particular, one may take
\begin{equation}\label{ch09:eq:weighted-test-second-variation}
 \varphi=u\Psi_{R,\gamma}q_\delta
\end{equation}
on a smooth stable hypersurface.  Substitution yields
\begin{equation}\label{ch09:eq:weighted-stability-revisited}
 \int_M|A|^2u^2\Psi^2w_\delta\chIdd\mu
 \le\int_M|\nabla(u\Psi q_\delta)|^2\chIdd\mu,
\end{equation}
which is the starting point of the present weighted estimate.  The subsequent product expansion is purely algebraic and does not require a second application of the second-variation formula.

For an immersed minimal hypersurface, the calculation is local and remains valid for compactly supported variations on the domain manifold.  For a varifold with singularities, additional care is required at the singular set: the smooth computation alone does not specify which test functions are admissible across singularities.  Accordingly, the admissible test functions are taken from the formulated stable-varifold theory.

The product rule gives
\begin{equation}\label{ch09:ac:weighted-product-gradient}
 \nabla_M(u\Psi q_\delta)
 =q_\delta\Psi\nabla_Mu+uq_\delta\nabla_M\Psi+u\Psi\nabla_Mq_\delta.
\end{equation}
Since
\begin{equation}\label{ch09:ac:weighted-q-gradient}
 \nabla_Mq_\delta=-\delta\frac{d}{1+d^2}q_\delta\nabla_Md,
\end{equation}
squaring \eqref{ch09:ac:weighted-product-gradient} produces three square terms and three cross terms.  The square terms are
\begin{equation}\label{ch09:ac:weighted-square-terms}
 w_\delta\Psi^2|\nabla_Mu|^2+u^2w_\delta|\nabla_M\Psi|^2
 +u^2\Psi^2|\nabla_Mq_\delta|^2.
\end{equation}
For the cross terms, Young's inequality yields
\begin{align}
 2|u|\Psi w_\delta|\langle\nabla u,\nabla\Psi\rangle|
 &\le\varepsilon w_\delta\Psi^2|\nabla u|^2
 +\varepsilon^{-1}u^2w_\delta|\nabla\Psi|^2,\label{ch09:ac:weighted-cross-1}\\
 2|u|\Psi^2q_\delta|\langle\nabla u,\nabla q_\delta\rangle|
 &\le\varepsilon w_\delta\Psi^2|\nabla u|^2
 +\varepsilon^{-1}u^2\Psi^2|\nabla q_\delta|^2,\label{ch09:ac:weighted-cross-2}\\
 2u^2\Psi q_\delta|\langle\nabla\Psi,\nabla q_\delta\rangle|
 &\le u^2w_\delta|\nabla\Psi|^2+u^2\Psi^2|\nabla q_\delta|^2.\label{ch09:ac:weighted-cross-3}
\end{align}
The actual weight-gradient square contains $|\nabla_Md|^2\le1$, so it is majorized by $\mathcal W_{R,\gamma}$.  Adding all terms gives \eqref{ch09:ac:weighted-stability-inequality}.
\end{proof}

\begin{lemma}\label{ch09:prop:cutoff-smoothing}
For the even radial extension of the double-layer cutoff, standard mollification gives smooth even approximants with uniformly bounded derivatives and convergence in every finite local $L^p$ norm. Under the interface-null assumption, the corresponding weighted energies converge as well.
\label{ch09:detail:cutoff-smoothing}
\end{lemma}
\begin{proof}
The Lipschitz cutoff is sufficient for the integral identities, but some applications prefer smooth test functions.  We now construct smooth radial approximations and verify the convergence needed for the weighted energies.

Fix $R,\gamma$ as in the condition $R^{\gamma-1}>2$, and let $\psi:\chIR\to[0,1]$ be the even extension of $d\mapsto\Psi_{R,\gamma}(d)$:
\begin{equation}\label{ch09:eq:radial-cutoff-extension}
 \psi(t)=\Psi_{R,\gamma}(|t|),\qquad t\in\chIR.
\end{equation}
It is bounded Lipschitz and compactly supported.  Choose an even nonnegative $\eta\in C_c^\infty((-1,1))$ with $\int\eta=1$, and set $\eta_\varepsilon(t)=\varepsilon^{-1}\eta(t/\varepsilon)$.  Define
\begin{equation}\label{ch09:eq:cutoff-mollification}
 \psi_\varepsilon(t)=(\eta_\varepsilon*\psi)(t)
 =\int_\chIR\psi(t-s)\eta_\varepsilon(s)\chIdd s.
\end{equation}
The following properties follow directly from this formula.

For every $\varepsilon>0$, $\psi_\varepsilon$ is smooth, even, and satisfies $0\le\psi_\varepsilon\le1$.  Its support is contained in $[-R^\gamma-\varepsilon,R^\gamma+\varepsilon]$.  Moreover,
\begin{align}
 \psi_\varepsilon&\to\psi\quad\text{uniformly on }\chIR,\label{ch09:eq:cutoff-uniform-convergence}\\
 \psi_\varepsilon'&\to\psi'\quad\text{in }L^p_{\mathrm{loc}}(\chIR)
 \quad(1\le p<\infty).\label{ch09:eq:cutoff-derivative-convergence}
\end{align}
After passing to a subsequence, the derivatives also converge almost everywhere.  More precisely, for the present piecewise-smooth profile,
\begin{equation}\label{ch09:eq:cutoff-pointwise-derivative}
 \psi_\varepsilon'(t)\longrightarrow\psi'(t)
 \qquad\left(t\notin\{0,\pm R,\pm2R,\pm R^\gamma\}\right),
\end{equation}
and $\psi_\varepsilon'(0)=0$ for every $\varepsilon$.

Smoothness follows by differentiating under the integral.  Evenness follows because $\psi$ and $\eta$ are even:
\begin{equation}\label{ch09:eq:even-mollifier}
 \psi_\varepsilon(-t)=\int\psi(-t-s)\eta_\varepsilon(s)\chIdd s
 =\int\psi(t-u)\eta_\varepsilon(u)\chIdd u=\psi_\varepsilon(t).
\end{equation}
The bounds $0\le\psi_\varepsilon\le1$ follow from $0\le\psi\le1$ and the unit mass of $\eta_\varepsilon$.  If $|t|>R^\gamma+\varepsilon$, every $t-s$ sampled by the mollifier has modulus greater than $R^\gamma$, so $\psi_\varepsilon(t)=0$.

If $L_\psi$ is the Lipschitz constant of $\psi$, then
\begin{equation}\label{ch09:eq:cutoff-uniform-estimate}
 |\psi_\varepsilon(t)-\psi(t)|
 \le\int|\psi(t-s)-\psi(t)|\eta_\varepsilon(s)\chIdd s
 \le L_\psi\varepsilon,
\end{equation}
which proves uniform convergence.  Since $\psi'$ is bounded and compactly supported, its mollifications converge to $\psi'$ in every finite local $L^p$ norm.  Almost-everywhere convergence for a subsequence is a general consequence of $L^p$ convergence.

For the stronger pointwise statement, differentiate the convolution and use the unit mass of $\eta_\varepsilon$:
\begin{equation}\label{ch09:eq:cutoff-derivative-difference}
 \psi_\varepsilon'(t)-\psi'(t)
 =\int_{-\varepsilon}^{\varepsilon}
 (\psi'(t-s)-\psi'(t))\eta_\varepsilon(s)\chIdd s.
\end{equation}
Outside the indicated interfaces, $\psi'$ is continuous on a fixed neighborhood of $t$.  The integrand therefore tends to zero uniformly for $|s|\le\varepsilon$, proving \eqref{ch09:eq:cutoff-pointwise-derivative}.  At $t=0$, evenness gives $\psi_\varepsilon'(0)=0$.  The same convolution formula also gives the $\varepsilon$-independent bound
\begin{equation}\label{ch09:eq:cutoff-derivative-uniform-bound}
 |\psi_\varepsilon'(t)|\le L_\psi.
\end{equation}

Because $\psi_\varepsilon$ is even and smooth, the ambient function
\begin{equation}\label{ch09:eq:ambient-smooth-cutoff}
 \Psi_\varepsilon(x)=\psi_\varepsilon(|x-o|)
\end{equation}
is smooth also at $x=o$.  Indeed, an even smooth function of $t$ has vanishing odd derivatives at zero and can be written as a smooth function of $t^2$.

For the energy limits, one additional measure-theoretic point must be addressed.  Convergence in $L^p_{\mathrm{loc}}(\chIR)$ or ambient almost-everywhere convergence does not by itself imply convergence $\|V\|$-almost everywhere: a hypersurface is null for ambient Lebesgue measure.  We therefore use the explicit interface set
\begin{equation}\label{ch09:eq:cutoff-interface-set}
 \mathcal I_R=\{x:d(x)\in\{R,2R,R^\gamma\}\}
\end{equation}
and assume that $\mu(\mathcal I_R\cap M)=0$, where $d\mu=d\HH^n\llcorner M$.  For a locally finite measure, only countably many radii can carry positive spherical measure.  Thus, when smoothing is desired, an arbitrarily nearby admissible radius can be chosen so that the three interfaces are $\mu$-null.  The general proof of Proposition \ref{ch09:ac:weighted-stability} does not need this generic-radius choice because it directly admits the Lipschitz test function.

Assume now that $M$ is properly immersed and that the interfaces are $\mu$-null.  For $0<\varepsilon\le1$, every approximant is supported in the fixed ambient ball $\overline B_{R^\gamma+1}(o)$, whose intersection with $M$ is compact.  Moreover,
\begin{align}
 \nabla_M\Psi_\varepsilon
 &=\psi_\varepsilon'(d)\nabla_Md,\label{ch09:eq:mollified-tangential-gradient}\\
 |\nabla_M\Psi_\varepsilon|
 &\le L_\psi|\nabla_Md|\le L_\psi.
 \label{ch09:eq:mollified-tangential-bound}
\end{align}
Away from $\mathcal I_R$, equation \eqref{ch09:eq:cutoff-pointwise-derivative} gives $\nabla_M\Psi_\varepsilon\to\nabla_M\Psi$.  All the coefficients $u^2w_\delta$, $|\nabla u|^2w_\delta$, and $|A|^2u^2w_\delta$ are bounded on the fixed compact support.  Dominated convergence therefore gives
\begin{align}
 \mathcal G_{R,\gamma}^{(\varepsilon)}(u)&\to\mathcal G_{R,\gamma}(u),
 \label{ch09:eq:G-mollified-limit}\\
 \mathcal C_{R,\gamma}^{(\varepsilon)}(u)&\to\mathcal C_{R,\gamma}(u),
 \label{ch09:eq:C-mollified-limit}\\
 \mathcal W_{R,\gamma}^{(\varepsilon)}(u)&\to\mathcal W_{R,\gamma}(u),
 \label{ch09:eq:W-mollified-limit}\\
 \int_M|A|^2u^2\Psi_\varepsilon^2w_\delta\,d\mu
 &\to\int_M|A|^2u^2\Psi^2w_\delta\,d\mu.
 \label{ch09:eq:stability-left-mollified-limit}
\end{align}
For the cutoff energy, the uniform bound \eqref{ch09:eq:mollified-tangential-bound} dominates both squared gradients; there is no appeal to ambient $L^2$ convergence on the measure-zero hypersurface.  The other limits use uniform convergence of $\Psi_\varepsilon$ and its square.

Applying stability to $u\Psi_\varepsilon q_\delta$ and using \eqref{ch09:eq:G-mollified-limit}--\eqref{ch09:eq:stability-left-mollified-limit} thus yields the weighted stability inequality under the interface-null assumption.  The general Lipschitz argument gives the same inequality without that assumption.  The smoothing argument uses convergence of the energies rather than identical gradient supports or pointwise gradient bounds for $\Psi_\varepsilon$ and $\Psi$.
\end{proof}

\begin{corollary}\label{ch09:ac:three-error-roles}
The cutoff error $\mathcal C_{R,\gamma}$ splits exactly into the inner and outer annular integrals in Proposition \ref{ch09:ac:cutoff-energy}.  The weight error satisfies
\begin{equation}\label{ch09:ac:weight-error-lift}
 \mathcal W_{R,\gamma}(u)
 \le\delta^2\int_Mu^2\Psi^2w_{\delta+1}\,d\mu.
\end{equation}
\end{corollary}

\begin{proof}
The first assertion is Proposition \ref{ch09:ac:cutoff-energy}.  The second follows from $d^2/(1+d^2)^2\le(1+d^2)^{-1}$ and $w_{\delta+1}=w_\delta/(1+d^2)$.
\end{proof}

\begin{proposition}
Under Euclidean volume growth and annular bounds on $u$, the inner and outer cutoff errors satisfy dyadic geometric-series estimates. Their convergence thresholds coincide with those obtained by polar integration.
\end{proposition}
\begin{proof}
Consider the integrand in \eqref{ch09:ac:Cout-exact}.  On $A_k$, $d^{-2}\le2^{-2k}$.  If $|u|\le U_k$ on $A_k$, then
\begin{equation}\label{ch09:eq:dyadic-outer-annulus}
 \int_{A_k}u^2w_\delta d^{-2}\chIdd\mu
 \le2^n\Lambda U_k^2 2^{(n-2\delta-2)k}.
\end{equation}
Suppose $2R=2^K$ and sum over $k\ge K$.  The outer cutoff error is bounded by
\begin{equation}\label{ch09:eq:dyadic-Cout-sum}
 \mathcal C_{\mathrm{out}}
 \le\frac{2^n\Lambda}{4L^2}
 \sum_{k=K}^\infty U_k^2 2^{(n-2\delta-2)k}.
\end{equation}
If $U_k$ is uniformly bounded and $\delta>n/2-1$, the geometric series converges and
\begin{equation}\label{ch09:eq:dyadic-Cout-convergent}
 \mathcal C_{\mathrm{out}}
 \le\frac{C(n,\delta,\Lambda)\sup_kU_k^2}{L^2}
 2^{(n-2\delta-2)K}.
\end{equation}
This gives the weighted-integrability threshold $\delta>n/2-1$ for bounded $u$.  The compact embedding theorem uses the zero-order weighted norm and requires no such threshold.

At $\delta=n/2-1$, the exponent is zero and bounded $U_k$ give a harmonic rather than geometric series.  Convergence then requires additional decay of $U_k$.  For example, $U_k^2\le C(k+1)^{-1-\varepsilon}$ with $\varepsilon>0$ suffices.  This is a more precise condition than merely asserting a critical-index identity.

On an inner annulus with $R=2^K$, the estimate \eqref{ch09:ac:Cin-exact} can be localized.  For bounded $u$,
\begin{equation}\label{ch09:eq:dyadic-Cin-annulus}
 \mathcal C_{\mathrm{in}}(2^K,u)
 \le C(n,\delta,\Lambda)2^{-2K}2^{(n-2\delta)K}
 =C2^{(n-2\delta-2)K}.
\end{equation}
The exponent is exactly the one obtained by direct polar integration on a plane.  It tends to zero when $\delta>n/2-1$, remains of order one at equality, and can grow below equality.  The dyadic and polar calculations therefore agree on both the exponent and the critical case.

To apply these estimates with $u=|A|$, one must establish bounds for $|A|$ on each $A_k$ and verify the corresponding series.  For instance, a bound $|A|\le C d^{-1}$ permits the choice $U_k=C2^{-k}$ in \eqref{ch09:eq:dyadic-function-basic}, and the resulting weighted $L^2$ series has exponent $n-2\delta-2$.  The curvature bound is an independent geometric input.

These estimates therefore distinguish three distinct statements:
\begin{enumerate}
 \item algebraic convergence of a weighted series;
 \item a geometric curvature bound that supplies the pointwise or annular input;
 \item compactness of a Sobolev embedding, which follows from a different zero-order argument.
\end{enumerate}
Keeping them separate prevents the compactness threshold, the cutoff-integrability threshold, and the Bernstein rigidity mechanism from being interchanged without proof.
\end{proof}

\subsection{Supercritical Weighted Integrability}
\begin{proposition}\label{ch09:ac:supercritical-density}
If $\mu(B_R)\le\Lambda R^n$ and $\delta>n/2$, then
\begin{equation}\label{ch09:ac:supercritical-global}
 \int_{\chIR^{n+1}}w_\delta\,d\mu
 \le2\delta\Lambda\left(\frac1{n+2}+\frac1{2\delta-n}\right).
\end{equation}
For a plane through $o$,
\begin{equation}\label{ch09:ac:supercritical-plane}
 \int_{\chIR^n}(1+|x|^2)^{-\delta}\,dx
 =\frac{n\omega_n}{2}B(n/2,\delta-n/2)
 =\frac{\pi^{n/2}\Gamma(\delta-n/2)}{\Gamma(\delta)}.
\end{equation}
\end{proposition}
\begin{proof}
The boundary term in the radial distribution identity tends to zero because $n-2\delta<0$.  The remaining integral is bounded by
\begin{equation}\label{ch09:ac:supercritical-proof-integral}
 2\delta\Lambda\left(\int_0^1r^{n+1}\,dr+\int_1^\infty r^{n-2\delta-1}\,dr\right),
\end{equation}
which gives \eqref{ch09:ac:supercritical-global}.  On a plane, polar coordinates and $t=r^2$ give the beta integral in \eqref{ch09:ac:supercritical-plane}.
\end{proof}

\begin{remark}
For $n=3$ at the critical index $\delta=3/2$, Proposition \ref{ch09:ac:critical-log} gives
\begin{equation}\label{ch09:eq:critical-n3-example}
 \int_{B_R}w_{3/2}\chIdd\HH^3=4\pi(\log R+O(1)).
\end{equation}
In particular, the unmodified outer density grows logarithmically, while division by $\log R$ yields the finite limit $4\pi$.

For $n=3$ and $\delta=2>n/2$, the beta formula \eqref{ch09:ac:supercritical-plane} gives
\begin{equation}\label{ch09:eq:supercritical-n3-example}
 \int_{\chIR^3}(1+|x|^2)^{-2}\chIdd x
 =\frac{\pi^{3/2}\Gamma(1/2)}{\Gamma(2)}=\pi^2.
\end{equation}
This agrees with the standard value of the integral and demonstrates that global weighted integrability, rather than logarithmic normalization, is the correct statement in the supercritical regime.
\end{remark}

\begin{proposition}
At the critical index, dyadic annuli give logarithmic growth. In the supercritical regime, their weighted masses form a convergent geometric series with an explicit tail bound.
\end{proposition}
\begin{proof}
At $\delta=n/2$, \eqref{ch09:eq:dyadic-weighted-basic} becomes
\begin{equation}\label{ch09:eq:dyadic-critical-annulus}
 \int_{A_k}w_{n/2}\chIdd\mu\le2^n\Lambda.
\end{equation}
Hence $K$ annuli contribute at most $2^n\Lambda K$.  Since $K=\log(2^K)/\log2$, this is the dyadic form of logarithmic growth.

For $\delta>n/2$, the terms have negative exponent and form a convergent geometric series.  For every $K\ge0$,
\begin{align}
 \int_{d\ge2^K}w_\delta\chIdd\mu
 &\le2^n\Lambda\sum_{k=K}^\infty2^{(n-2\delta)k}\notag\\
 &=\frac{2^n\Lambda}{1-2^{n-2\delta}}2^{(n-2\delta)K}.
 \label{ch09:eq:dyadic-supercritical-tail}
\end{align}
Taking $K=0$ and adding $\mu(B_1)\le\Lambda$ yields global weighted integrability, with an explicit dyadic constant different from but comparable to Proposition \ref{ch09:ac:supercritical-density}.
\end{proof}

\section{Basic Properties of Weighted Spaces and Curvature Integrability}\label{ch09:section:weighted-space-basic-properties}

\begin{proposition}\label{ch09:ac:curvature-decay}
Let $M^n\to\chIR^{n+1}$ be a smooth properly immersed two-sided stable minimal hypersurface with $2\le n\le6$ and Euclidean volume growth.  Then there is a constant $C=C(n,M)$ such that
\begin{equation}\label{ch09:ac:curvature-pointwise}
 |A|(x)\le\frac{C}{1+d(x)},\qquad x\in M.
\end{equation}
\end{proposition}

\begin{proof}
Let $\Lambda$ be a Euclidean volume-growth constant for $M$, so that
\begin{equation}\label{ch09:ac:decay-volume-input}
 \HH^n(M\cap B_\rho(o))\le\Lambda\rho^n\qquad(\rho>0).
\end{equation}
Fix $x\in M$ and write $r=d(x)$.  For $r>0$, we apply Bellettini's Theorem 2 \cite[Theorem~2]{ch10:Bellettini2025} with center $x$, outer radius $2r$, and inner radius $r/4$.  Its parameter $R$ in the notation of that theorem is therefore $R=r/2$, because its outer ball is $B_{4R}(x)=B_{2r}(x)$.  The required mass quotient is estimated by
\begin{align}
 \frac{\HH^n(M\cap B_{2r}(x))}{(2r)^n}
 &\le\frac{\HH^n(M\cap B_{3r}(o))}{(2r)^n}\notag\\
 &\le\Lambda\frac{(3r)^n}{(2r)^n}
 =\left(\frac32\right)^n\Lambda.
 \label{ch09:ac:decay-mass-quotient}
\end{align}
Thus the smallness-free interior estimate supplies $\beta=\beta(n,(3/2)^n\Lambda)$ such that
\begin{equation}\label{ch09:ac:decay-interior-applied}
 \sup_{M\cap B_{r/4}(x)}|A|\le\frac{\beta}{r/2}=\frac{2\beta}{r}.
\end{equation}
Since $x$ belongs to the ball on the left, this gives $|A|(x)\le2\beta/r$.  In particular, for $r\ge1$,
\begin{equation}\label{ch09:ac:decay-large-scale}
 |A|(x)\le\frac{2\beta}{r}\le\frac{4\beta}{1+r}.
\end{equation}

It remains to treat the bounded region.  Because the immersion is proper, $M\cap\overline B_1(o)$ is compact.  Smoothness therefore gives
\begin{equation}\label{ch09:ac:decay-compact-part}
 C_0:=\sup_{x\in M\cap\overline B_1(o)}(1+d(x))|A|(x)<\infty.
\end{equation}
Taking $C=\max\{4\beta,C_0\}$ and combining \eqref{ch09:ac:decay-large-scale} with \eqref{ch09:ac:decay-compact-part} proves \eqref{ch09:ac:curvature-pointwise}.  The constant depends on $n$ and $\Lambda$, and on the compact-region bound; it is independent of the point $x$ and of the radius $r$ used in the argument.
\end{proof}

\begin{theorem}\label{ch09:ac:curvature-Lp}
Let $M^n\to\chIR^{n+1}$ be a smooth properly immersed two-sided stable minimal hypersurface with $2\le n\le6$ and Euclidean volume growth.  Let $p\ge2$ and $\delta>0$ satisfy
\begin{equation}\label{ch09:ac:curvature-Lp-condition}
 n-2\delta-p<0.
\end{equation}
Then there is $C=C(n,p,\delta,M)$ such that
\begin{equation}\label{ch09:ac:curvature-tail-global}
 \int_{d>R}|A|^p w_\delta\,d\mu
 \le C R^{n-2\delta-p},\qquad R\ge1,
\end{equation}
and in particular $\int_M|A|^p w_\delta\,d\mu<\infty$.  If $\delta>n/2-1$, this conclusion holds for every $p\ge2$.
\end{theorem}

\begin{proof}
Put
\begin{equation}\label{ch09:ac:tail-a-definition}
 a=n-2\delta-p<0.
\end{equation}
By Proposition \ref{ch09:ac:curvature-decay}, there is $C_A=C_A(n,M)$ such that $|A|(x)\le C_A(1+d(x))^{-1}$.  Let $\Lambda$ be the Euclidean volume-growth constant.  For $k\ge0$, define
\begin{equation}\label{ch09:ac:tail-annulus}
 A_k=\{x:2^k\le d(x)<2^{k+1}\}.
\end{equation}
On $A_k$, the curvature and weight estimates are
\begin{align}
 |A|^p&\le C_A^p(1+d)^{-p}\le C_A^p2^{-pk},
 \label{ch09:ac:tail-curvature-on-annulus}\\
 w_\delta&=(1+d^2)^{-\delta}\le2^{-2\delta k}.
 \label{ch09:ac:tail-weight-on-annulus}
\end{align}
Moreover,
\begin{equation}\label{ch09:ac:tail-annular-mass}
 \mu(A_k)\le\mu(B_{2^{k+1}}(o))
 \le\Lambda2^{(k+1)n}=2^n\Lambda2^{kn}.
\end{equation}
Combining \eqref{ch09:ac:tail-curvature-on-annulus}--\eqref{ch09:ac:tail-annular-mass} yields
\begin{equation}\label{ch09:ac:curvature-annulus-integral}
 \int_{A_k}|A|^p w_\delta\,d\mu
 \le C_A^p2^n\Lambda2^{(n-2\delta-p)k}
 =C_A^p2^n\Lambda2^{ak}.
\end{equation}

Now fix $R\ge1$ and set
\begin{equation}\label{ch09:ac:tail-k0}
 k_0=\lfloor\log_2R\rfloor,
 \qquad 2^{k_0}\le R<2^{k_0+1}.
\end{equation}
The region $\{d>R\}$ is contained in $\bigcup_{k\ge k_0}A_k$.  Since $a<0$, the geometric series converges, and \eqref{ch09:ac:curvature-annulus-integral} gives
\begin{align}
 \int_{d>R}|A|^p w_\delta\,d\mu
 &\le C_A^p2^n\Lambda\sum_{k=k_0}^{\infty}2^{ak}\notag\\
 &=C_A^p2^n\Lambda\frac{2^{ak_0}}{1-2^a}.
 \label{ch09:ac:curvature-geometric-tail}
\end{align}
From $k_0>\log_2R-1$ and $a<0$, we obtain
\begin{equation}\label{ch09:ac:tail-k0-to-R}
 2^{ak_0}\le2^{-a}R^a.
\end{equation}
Substitution into \eqref{ch09:ac:curvature-geometric-tail} proves the explicit bound
\begin{equation}\label{ch09:ac:curvature-tail-constant}
 \int_{d>R}|A|^p w_\delta\,d\mu
 \le\frac{C_A^p2^{n-a}\Lambda}{1-2^a}R^{n-2\delta-p}.
\end{equation}
This proves \eqref{ch09:ac:curvature-tail-global}, with convergence guaranteed by the strict inequality $a<0$.

For global integrability, take $R=1$ in \eqref{ch09:ac:curvature-tail-constant}.  The remaining region $M\cap\overline B_1(o)$ is compact by properness, and $|A|^p w_\delta$ is continuous there.  Hence
\begin{equation}\label{ch09:ac:curvature-global-split}
 \int_M|A|^p w_\delta\,d\mu
 =\int_{d\le1}|A|^p w_\delta\,d\mu
 +\int_{d>1}|A|^p w_\delta\,d\mu<\infty.
\end{equation}
Finally, if $\delta>n/2-1$, then
\begin{equation}\label{ch09:ac:curvature-delta-two-regime}
 n-2\delta-2<0,
 \qquad a=n-2\delta-2-(p-2)\le n-2\delta-2<0
\end{equation}
for every $p\ge2$.  Thus the same proof applies throughout that range of $\delta$.
\end{proof}

\begin{corollary}\label{ch09:ac:curvature-cutoff-errors}
Under the hypotheses of Theorem \ref{ch09:ac:curvature-Lp} with $p=2$ and $\delta>n/2-1$, the weighted inner and outer cutoff energies with $u=|A|$ satisfy
\begin{align}
 \mathcal C_{\mathrm{in}}(R,|A|)&\le C R^{n-2\delta-4},\label{ch09:ac:curvature-Cin}\\
 \mathcal C_{\mathrm{out}}(R,\gamma,|A|)
 &\le C\frac{R^{n-2\delta-4}}{L(R,\gamma)^2}.\label{ch09:ac:curvature-Cout}
\end{align}
Both tend to zero as $R\to\infty$.
\end{corollary}

\begin{proof}
On the inner annulus, $|A|^2\le C d^{-2}$ and $|\nabla\Psi|^2=(2R)^{-2}$.  The annular weighted mass has exponent $n-2\delta$, giving the additional factor $R^{-4}$.  On the outer annulus, $|A|^2|\nabla\Psi|^2\le C d^{-4}L^{-2}$, and dyadic summation gives the same negative power with the extra $L^{-2}$.
\end{proof}

\section{Weighted Allard-Type Regularity}\label{ch09:section:weighted-allard-regularity}
\subsection{Structural Regularity and Multiplicity Quantization}

\paragraph{Structural regularity input.}
We use Wickramasekera's Regularity and Compactness Theorem \cite[Theorem~3.1]{ch10:Wick2014}: a stable stationary integral $n$-varifold satisfying the $\alpha$-Structural Hypothesis for some $\alpha\in(0,1/2)$ is a smooth embedded hypersurface with constant positive integer multiplicity on each component when $n\le6$, has discrete singular set when $n=7$, and has singular set of Hausdorff dimension at most $n-7$ when $n\ge8$.

\begin{proposition}\label{ch09:ac:weighted-Allard}
Let $V$ be an integral $n$-varifold and let $0<\delta<n/2$.  At every scale $R>0$,
\begin{equation}\label{ch09:ac:weighted-inner-Allard}
 \frac{\|V\|(B_R(o))}{\omega_nR^n}
 \le\frac{(1+R^2)^\delta}{\omega_n}D_{\mathrm{in},\delta}(R).
\end{equation}
For $\varepsilon_A>0$, the condition
\begin{equation}\label{ch09:ac:weighted-inner-Allard-smallness}
 \frac{(1+R^2)^\delta}{\omega_n}D_{\mathrm{in},\delta}(R)
 \le1+\varepsilon_A
\end{equation}
implies $\|V\|(B_R(o))\le(1+\varepsilon_A)\omega_nR^n$.
\end{proposition}

\begin{proof}
On $B_R(o)$, $w_\delta\ge(1+R^2)^{-\delta}$.  Consequently,
\begin{equation}\label{ch09:ac:weighted-inner-Allard-proof}
 (1+R^2)^{-\delta}\|V\|(B_R(o))
 \le\int_{B_R(o)}w_\delta\,d\|V\|
 =R^nD_{\mathrm{in},\delta}(R).
\end{equation}
Dividing by $\omega_nR^n$ gives \eqref{ch09:ac:weighted-inner-Allard}.  Substitution of \eqref{ch09:ac:weighted-inner-Allard-smallness} then gives the displayed mass bound used in Allard's small-mass normalization \cite[Chapter~5, (5.1)]{ch08:SimonGMT2014}.
\end{proof}
\begin{remark}
The factor $(1+R^2)^\delta$ is part of the scale normalization.  The outer density has a different small-scale power and serves instead as a large-scale control.
\end{remark}

\begin{proposition}\label{ch09:ac:multiplicity-quantization}
For an affine hyperplane $P$ through $o$ and an integer $m\ge1$,
\begin{equation}\label{ch09:ac:multiplicity-density}
 \Theta_\delta(\|v(P,m)\|,o)
 =m\frac{n\omega_n}{n-2\delta},
 \qquad0<\delta<n/2.
\end{equation}
Consequently, the flat multiplicity spectrum is exactly the sequence $m\,n\omega_n/(n-2\delta)$, with no additional gap constant required.
\end{proposition}
\begin{remarkstar}
A related perspective appears in scale-normalized curvature defects for isolated conical singularities \cite{zeng:ch07}. The present chapter uses the endpoint density expansion to compare multiplicity and singularity directly with the earlier weighted frameworks; this clarifies which estimates are intrinsic to the current construction and which belong to the cited framework.
\end{remarkstar}

\begin{proof}
The exact planar density computation gives the case $m=1$.  Every weighted integral and both normalized densities are linear in $m$, proving \eqref{ch09:ac:multiplicity-density}.
\end{proof}

\subsection{Hausdorff Measure and Sobolev Capacity}
A point has zero Dirichlet two-capacity in every ambient dimension at least two: for $n\ge3$, linear radial cutoffs have energy $O(\varepsilon^{n-2})$; for $n=2$, logarithmic cutoffs have energy $O(1/\log(1/\varepsilon))$.  In contrast, a smooth codimension-one segment has $\HH^n$-measure zero but positive Dirichlet capacity.  Indeed, along every normal line through the segment, a cutoff equal to one on the segment must descend to zero, and one-dimensional Cauchy--Schwarz gives a uniform positive energy lower bound.  Consequently, approximation across a singular set requires capacity and curvature-integrability information, not merely $\HH^n(\sing V)=0$.

\section{Rigidity Theorems and Sharpness}\label{ch09:section:rigidity-theorems-sharpness}
\subsection{Curvature Decay and the Stability--Simons Cutoff Inequality}

\begin{theorem}\label{ch09:ac:ssy-cutoff}
Let $M^n$ be a smooth two-sided stable minimal hypersurface in $\chIR^{n+1}$ with $n\ge2$, and let
\begin{equation}\label{ch09:ac:p-range}
 2\le p<2+\sqrt{\frac2n}.
\end{equation}
For every compactly supported Lipschitz cutoff $\Psi$ with $0\le\Psi\le1$, there is a constant $C=C(n,p)$ such that
\begin{equation}\label{ch09:ac:ssy-cutoff-inequality}
 \int_M|A|^{2p}\Psi^{2p}\,d\mu
 \le C(n,p)\int_M|A|^{2p-2}\Psi^{2p-2}|\nabla\Psi|^2\,d\mu.
\end{equation}
\end{theorem}

\begin{proof}
We use the positive regularization $u_\tau=(|A|^2+\tau^2)^{1/2}$ with constants independent of $\tau$, so the estimate also includes the zero set of $|A|$.  The argument first regularizes the curvature, then combines stability with the Simons inequality, and finally passes to the limit.  Write $u=|A|$ and, for $\tau>0$, set
\begin{equation}\label{ch09:ac:ssy-regularized-u}
 u_\tau=(u^2+\tau^2)^{1/2},\qquad
 \nabla u_\tau=\frac{\nabla(u^2)}{2u_\tau}.
\end{equation}
The Simons identity for a minimal hypersurface gives
\begin{equation}\label{ch09:ac:ssy-f-identity}
 \tfrac12\Delta(u^2)=|\nabla A|^2-u^4.
\end{equation}
Differentiating $u_\tau^2=u^2+\tau^2$ and using \eqref{ch09:ac:ssy-f-identity}, we obtain the smooth identity
\begin{align}
 u_\tau\Delta u_\tau
 &=\tfrac12\Delta(u^2)-|\nabla u_\tau|^2\notag\\
 &=|\nabla A|^2-u^4-|\nabla u_\tau|^2.
 \label{ch09:ac:ssy-regularized-laplacian}
\end{align}
On $\{u>0\}$, $|\nabla u_\tau|=(u/u_\tau)|\nabla u|\le|\nabla u|$.  Since $u_\tau^2-u^2=\tau^2$, the refined Kato inequality therefore yields
\begin{align}
 u_\tau\Delta u_\tau+u^2u_\tau^2
 &=|\nabla A|^2-|\nabla u_\tau|^2+\tau^2u^2\notag\\
 &\ge|\nabla A|^2-|\nabla u|^2
 \ge\frac2n|\nabla u|^2
 \ge\frac2n|\nabla u_\tau|^2.
 \label{ch09:ac:ssy-regularized-kato}
\end{align}
On $\{u=0\}$, $\nabla(u^2)=0$ and hence $\nabla u_\tau=0$; \eqref{ch09:ac:ssy-regularized-laplacian} gives $u_\tau\Delta u_\tau+u^2u_\tau^2=|\nabla A|^2\ge0$.  Thus \eqref{ch09:ac:ssy-regularized-kato} holds at every point.

Fix $\alpha\ge1$ and a compactly supported Lipschitz function $\eta$.  The compactly supported Lipschitz function $u_\tau^\alpha\eta$ is admissible in the stability inequality.  Indeed, on a bounded smooth domain containing its support, mollification gives compactly supported smooth functions converging in $H^1$ and uniformly, so both sides of the stability inequality pass to the limit.  Its first factor is smooth.  Define
\begin{align}
 E_\tau&=\int u_\tau^{2\alpha-2}|\nabla u_\tau|^2\eta^2,\label{ch09:ac:ssy-Etau}\\
 F_\tau&=\int u^2u_\tau^{2\alpha}\eta^2,\label{ch09:ac:ssy-Ftau}\\
 H_\tau&=\int u_\tau^{2\alpha}|\nabla\eta|^2,\label{ch09:ac:ssy-Htau}\\
 J_\tau&=\int u_\tau^{2\alpha-1}\eta|\nabla u_\tau||\nabla\eta|.
 \label{ch09:ac:ssy-Jtau}
\end{align}
Expanding the gradient of the stability test function gives
\begin{align}
 |\nabla(u_\tau^\alpha\eta)|^2
 ={}&\alpha^2u_\tau^{2\alpha-2}|\nabla u_\tau|^2\eta^2\notag\\
 &+2\alpha u_\tau^{2\alpha-1}\eta
 \langle\nabla u_\tau,\nabla\eta\rangle
 +u_\tau^{2\alpha}|\nabla\eta|^2.
 \label{ch09:ac:ssy-test-gradient}
\end{align}
Consequently, stability implies
\begin{equation}\label{ch09:ac:stability-alpha}
 F_\tau\le\alpha^2E_\tau+2\alpha J_\tau+H_\tau.
\end{equation}
For every $\delta\in(0,1)$, Young's inequality with a factor $\delta\alpha^2$ gives
\begin{equation}\label{ch09:ac:stability-EFH}
 2\alpha J_\tau\le\delta\alpha^2E_\tau+\delta^{-1}H_\tau,
 \qquad
 F_\tau\le(1+\delta)\alpha^2E_\tau+(1+\delta^{-1})H_\tau.
\end{equation}

Next, multiply \eqref{ch09:ac:ssy-regularized-kato} by $u_\tau^{2\alpha-2}\eta^2$ and integrate.  Writing
\begin{equation}\label{ch09:ac:ssy-signed-cross}
 K_\tau=\int u_\tau^{2\alpha-1}\eta
 \langle\nabla u_\tau,\nabla\eta\rangle,
\end{equation}
integration by parts produces
\begin{align}
 \int u_\tau^{2\alpha-1}\Delta u_\tau\,\eta^2
 ={}&-(2\alpha-1)\int u_\tau^{2\alpha-2}|\nabla u_\tau|^2\eta^2\notag\\
 &-2\int u_\tau^{2\alpha-1}\eta
 \langle\nabla u_\tau,\nabla\eta\rangle\notag\\
 ={}&-(2\alpha-1)E_\tau-2K_\tau.
 \label{ch09:ac:ssy-integration-by-parts}
\end{align}
There is no boundary term because $\eta$ has compact support.  Hence
\begin{equation}\label{ch09:ac:simons-integrated-alpha}
 (2\alpha-1+2/n)E_\tau\le F_\tau-2K_\tau.
\end{equation}
Cauchy--Schwarz and Young's inequality give
\begin{equation}\label{ch09:ac:ssy-cross-young}
 -2K_\tau\le2J_\tau\le2E_\tau^{1/2}H_\tau^{1/2}
 \le\varepsilon E_\tau+\varepsilon^{-1}H_\tau
\end{equation}
for every $\varepsilon>0$.  Set
\begin{equation}\label{ch09:ac:ssy-K0}
 K_0=2\alpha-1+\frac2n.
\end{equation}
If $0<\varepsilon<K_0$, substitution of \eqref{ch09:ac:ssy-cross-young} into \eqref{ch09:ac:simons-integrated-alpha} yields
\begin{equation}\label{ch09:ac:E-by-FH}
 E_\tau\le\frac1{K_0-\varepsilon}F_\tau
 +\frac{\varepsilon^{-1}}{K_0-\varepsilon}H_\tau.
\end{equation}
Combining \eqref{ch09:ac:stability-EFH} and \eqref{ch09:ac:E-by-FH}, we obtain
\begin{align}
 \left(1-\frac{(1+\delta)\alpha^2}{K_0-\varepsilon}\right)F_\tau
 \le{}&\left[1+\delta^{-1}
 +\frac{(1+\delta)\alpha^2\varepsilon^{-1}}{K_0-\varepsilon}\right]H_\tau.
 \label{ch09:ac:absorption-condition}
\end{align}
The coefficient of $F_\tau$ can be made positive exactly when
\begin{equation}\label{ch09:ac:ssy-alpha-strict}
 \alpha^2<K_0
 \quad\Longleftrightarrow\quad
 (\alpha-1)^2<\frac2n.
\end{equation}
Indeed, if \eqref{ch09:ac:ssy-alpha-strict} holds, choose $\varepsilon=(K_0-\alpha^2)/2$ and then $\delta>0$ so small that $(1+\delta)\alpha^2<K_0-\varepsilon$.  Both parameters are independent of $\tau$ and of the cutoff.  With these choices, \eqref{ch09:ac:absorption-condition} becomes
\begin{equation}\label{ch09:ac:ssy-uniform-tau}
 F_\tau\le C(n,\alpha)H_\tau.
\end{equation}

We now let $\tau\downarrow0$ with $0<\tau\le1$.  All integrands are supported in the compact support of $\eta$.  Since $0\le|\nabla u_\tau|\le|\nabla u|$ on $\{u>0\}$ and $\alpha\ge1$,
\begin{align}
 u^2u_\tau^{2\alpha}\eta^2
 &\le(u^2+1)^{\alpha+1}\eta^2,\label{ch09:ac:ssy-dominate-F}\\
 u_\tau^{2\alpha-2}|\nabla u_\tau|^2\eta^2
 &\le(u^2+1)^{\alpha-1}|\nabla u|^2\eta^2,\label{ch09:ac:ssy-dominate-E}\\
 u_\tau^{2\alpha}|\nabla\eta|^2
 &\le(u^2+1)^\alpha|\nabla\eta|^2.\label{ch09:ac:ssy-dominate-H}
\end{align}
The dominating functions are integrable on the compact support.  On the zero level set we interpret $\nabla u$ as the weak gradient of the locally Lipschitz function $u=|A|$.  The standard level-set property of Sobolev functions gives $\nabla u=0$ almost everywhere on $\{u=0\}$, which is consistent with the pointwise identity $\nabla u_\tau=0$ there.  Pointwise convergence on $\{u>0\}$, together with this zero-level-set convention, gives
\begin{equation}\label{ch09:ac:ssy-tau-limits}
 E_\tau\longrightarrow E,\qquad F_\tau\longrightarrow F,\qquad H_\tau\longrightarrow H,
\end{equation}
where $E,F,H$ are the corresponding unregularized integrals, with $E$ understood almost everywhere through the weak gradient just described.  Therefore \eqref{ch09:ac:ssy-uniform-tau} passes to the limit:
\begin{equation}\label{ch09:ac:ssy-unregularized-alpha}
 \int u^{2\alpha+2}\eta^2
 \le C(n,\alpha)\int u^{2\alpha}|\nabla\eta|^2.
\end{equation}

Finally, put $p=\alpha+1$ and $\eta=\Psi^p$.  The parameter conditions in \eqref{ch09:ac:ssy-alpha-strict} become
\begin{equation}\label{ch09:ac:alpha-range}
 2\le p<2+\sqrt{\frac2n},
\end{equation}
while
\begin{equation}\label{ch09:ac:eta-gradient}
 |\nabla\eta|^2=p^2\Psi^{2p-2}|\nabla\Psi|^2.
\end{equation}
Substituting these identities into \eqref{ch09:ac:ssy-unregularized-alpha} proves \eqref{ch09:ac:ssy-cutoff-inequality}, including the zero set of $|A|$.
\end{proof}

\begin{lemma}\label{ch09:ac:double-layer-decay}
Assume the hypotheses of Proposition \ref{ch09:ac:curvature-decay}, and let $\Psi=\Psi_{R,\gamma}$ be the double-layer cutoff.  If $p>n/2$, then the right-hand side of \eqref{ch09:ac:ssy-cutoff-inequality} tends to zero as $R\to\infty$.  More precisely, its inner and outer parts satisfy
\begin{align}
 \mathcal H_{\mathrm{in}}(R)&\le C R^{n-2p},\label{ch09:ac:Hin-decay}\\
 \mathcal H_{\mathrm{out}}(R)&\le C\frac{R^{n-2p}}{L(R,\gamma)^2},
 \qquad L(R,\gamma)\asymp\log R.\label{ch09:ac:Hout-decay}
\end{align}
\end{lemma}

\begin{proof}
Let $a=n-2p<0$.  Since $p>n/2\ge1$, we have $2p-2>0$.  Because $0\le\Psi\le1$ and $|\nabla_Md|\le1$, the powers $\Psi^{2p-2}$ and the radial projection can be bounded by one in both error terms.  We estimate the inner and outer supports separately.

On $R<d<2R$, the exact gradient formula gives $|\nabla\Psi|^2=(4R^2)^{-1}$.  Moreover, $|A|\le C_A(1+d)^{-1}\le C_Ad^{-1}$.  Therefore
\begin{align}
 \mathcal H_{\mathrm{in}}(R)
 &=\int_{R<d<2R}|A|^{2p-2}\Psi^{2p-2}
 |\nabla\Psi|^2\,d\mu\notag\\
 &\le\frac{C_A^{2p-2}}{4R^2}
 \int_{R<d<2R}d^{-(2p-2)}\,d\mu\notag\\
 &\le\frac{C_A^{2p-2}}4R^{-2p}\mu(B_{2R}(o))\notag\\
 &\le C_A^{2p-2}2^{n-2}\Lambda R^{n-2p}.
 \label{ch09:ac:Hin-computation}
\end{align}
The last line uses $\mu(B_{2R}(o))\le2^n\Lambda R^n$.  This proves \eqref{ch09:ac:Hin-decay} with an explicit dependence on the curvature and volume constants.

On the outer annulus, the logarithmic branch gives
\begin{equation}\label{ch09:ac:outer-gradient-again}
 |\nabla\Psi|^2=\frac1{4d^2L^2}.
\end{equation}
After bounding $\Psi^{2p-2}$ and $|\nabla_Md|^2$ by one, we obtain
\begin{align}
 \mathcal H_{\mathrm{out}}(R)
 &\le\frac{C_A^{2p-2}}{4L^2}
 \int_{2R<d<R^\gamma}d^{-(2p-2)}d^{-2}\,d\mu\notag\\
 &\le\frac{C_A^{2p-2}}{4L^2}
 \int_{d>2R}d^{-2p}\,d\mu.
 \label{ch09:ac:Hout-integral}
\end{align}
For $k\ge1$, put $B_k=\{2^kR<d\le2^{k+1}R\}$.  On $B_k$, $d^{-2p}\le(2^kR)^{-2p}$, while
\begin{equation}\label{ch09:ac:Hout-Bk-mass}
 \mu(B_k)\le\mu(B_{2^{k+1}R}(o))
 \le2^n\Lambda(2^kR)^n.
\end{equation}
Consequently,
\begin{align}
 \int_{d>2R}d^{-2p}\,d\mu
 &\le2^n\Lambda R^{n-2p}\sum_{k=1}^{\infty}2^{(n-2p)k}\notag\\
 &=2^n\Lambda R^a\frac{2^a}{1-2^a},
 \label{ch09:ac:Hout-dyadic}
\end{align}
where the geometric series converges because $a<0$.  Combining \eqref{ch09:ac:Hout-integral} and \eqref{ch09:ac:Hout-dyadic} gives
\begin{equation}\label{ch09:ac:Hout-explicit-constant}
 \mathcal H_{\mathrm{out}}(R)
 \le C_A^{2p-2}2^{n-2}\Lambda
 \frac{2^a}{1-2^a}\frac{R^{n-2p}}{L^2}.
\end{equation}
For fixed $\gamma>1$,
\begin{equation}\label{ch09:ac:Hout-log-asymptotic}
 L=(\gamma-1)\log R-\log2\asymp\log R,
\end{equation}
so \eqref{ch09:ac:Hout-decay} follows.  Finally,
\begin{equation}\label{ch09:ac:double-error-total-limit}
 \mathcal H_{\mathrm{in}}(R)+\mathcal H_{\mathrm{out}}(R)
 \le C R^{n-2p}(1+L^{-2})\longrightarrow0
\end{equation}
because $n-2p<0$.  Multiplication by the constant $C(n,p)$ in Theorem \ref{ch09:ac:ssy-cutoff} preserves the limit.
\end{proof}

\begin{theorem}\label{ch09:ac:cutoff-rigidity-low}
Let $M^n\to\chIR^{n+1}$ be a complete connected properly immersed two-sided stable minimal hypersurface with $2\le n\le5$ and Euclidean volume growth.  Then $M$ is an affine hyperplane.
\end{theorem}

\begin{proof}
The proof separates the exponent choice, the two cutoff errors, and the limiting argument.  We need a parameter satisfying both
\begin{equation}\label{ch09:ac:lowrigidity-p-two-conditions}
 2\le p<2+\sqrt{\frac2n}
 \quad\text{and}\quad p>\frac n2.
\end{equation}
The first condition permits the absorption in Theorem \ref{ch09:ac:ssy-cutoff}; the second makes the annular series in Lemma \ref{ch09:ac:double-layer-decay} converge.  Such a parameter exists precisely when
\begin{equation}\label{ch09:ac:p-existence}
 \max\left\{2,\frac n2\right\}<2+\sqrt{\frac2n}.
\end{equation}
For $n=2,3,4,5$, we may make the following explicit choices:
\begin{align}
 n=2:&\qquad p=2,
 &2<2+\sqrt{\frac22}=3,\qquad 2>\frac22,
 \label{ch09:ac:p-choice-n2}\\
 n=3:&\qquad p=2,
 &2<2+\sqrt{\frac23},\qquad 2>\frac32,
 \label{ch09:ac:p-choice-n3}\\
 n=4:&\qquad p=\frac94,
 &\frac94-2=\frac14,\qquad \frac1{16}<\frac12,\qquad \frac94>2,
 \label{ch09:ac:p-choice-n4}\\
 n=5:&\qquad p=\frac{64}{25},
 &\frac{64}{25}-2=\frac{14}{25},\qquad
 \frac{196}{625}<\frac25,\qquad \frac{64}{25}>\frac52.
 \label{ch09:ac:p-choice-n5}
\end{align}
Thus \eqref{ch09:ac:lowrigidity-p-two-conditions} holds in each case.  By contrast, at $n=6$ the required inequalities would imply
\begin{equation}\label{ch09:ac:p-choice-n6-empty}
 3<p<2+\sqrt{\frac13}<3,
\end{equation}
which is impossible.  Hence the required interval is empty at $n=6$, and the present absorption and annular-decay argument does not apply there.

The two-dimensional endpoint can also be checked directly from the defining estimates.  With $n=2$ and $p=2$, Theorem \ref{ch09:ac:ssy-cutoff} becomes
\begin{equation}\label{ch09:ac:n2-cutoff-specialization}
 \int_M|A|^4\Psi^4\,d\mu
 \le C\int_M|A|^2\Psi^2|\nabla\Psi|^2\,d\mu,
\end{equation}
while Lemma \ref{ch09:ac:double-layer-decay} gives
\begin{equation}\label{ch09:ac:n2-error-decay}
 \mathcal H_{\mathrm{in}}(R)+\mathcal H_{\mathrm{out}}(R)
 \le C R^{-2}\bigl(1+L(R,\gamma)^{-2}\bigr).
\end{equation}
Thus the cutoff error has an explicit $R^{-2}$ decay rate at the endpoint.  Proposition \ref{ch09:ac:curvature-decay} and Theorem \ref{ch09:ac:ssy-cutoff} both include $n=2$, so no separate curvature input is needed.

Fix one of the explicit values in \eqref{ch09:ac:p-choice-n2}--\eqref{ch09:ac:p-choice-n5}, and fix $\gamma>1$.  For all sufficiently large $R$, Definition \ref{ch09:ac:double-layer-definition} applies.  Theorem \ref{ch09:ac:ssy-cutoff} and Lemma \ref{ch09:ac:double-layer-decay} give
\begin{align}
 0\le\int_M|A|^{2p}\Psi_{R,\gamma}^{2p}\,d\mu
 &\le C(n,p)\left(\mathcal H_{\mathrm{in}}(R)+
 \mathcal H_{\mathrm{out}}(R)\right)\notag\\
 &\le C(n,p,M)R^{n-2p}
 \left(1+\frac1{L(R,\gamma)^2}\right).
 \label{ch09:ac:lowrigidity-uniform-cutoff}
\end{align}
Since $n-2p<0$ and
\begin{equation}\label{ch09:ac:lowrigidity-L-limit}
 L(R,\gamma)=(\gamma-1)\log R-\log2\longrightarrow\infty,
\end{equation}
the right side of \eqref{ch09:ac:lowrigidity-uniform-cutoff} tends to zero.

For every fixed $x\in M$, $\Psi_{R,\gamma}(x)=1$ whenever $R\ge d(x)$.  Consequently,
\begin{equation}\label{ch09:ac:lowrigidity-pointwise-cutoff}
 \lim_{R\to\infty}|A|^{2p}(x)\Psi_{R,\gamma}(x)^{2p}
 =|A|^{2p}(x).
\end{equation}
Since monotone convergence is not available in $R$, Fatou's lemma yields
\begin{align}
 \int_M|A|^{2p}\,d\mu
 &\le\liminf_{R\to\infty}
 \int_M|A|^{2p}\Psi_{R,\gamma}^{2p}\,d\mu\notag\\
 &=0.
 \label{ch09:ac:curvature-Lp-zero}
\end{align}
Thus $A=0$ almost everywhere, and smoothness gives $A\equiv0$.  The shape operator and the derivative of the Gauss map therefore vanish identically:
\begin{equation}\label{ch09:ac:lowrigidity-gauss-constant}
 D_V\nu=-A(V)=0\qquad(V\in TM),
\end{equation}
where $\nu$ is a unit normal and $A(V)$ denotes the shape operator applied to $V$.  Connectedness makes $\nu$ constant, so $M$ is contained in an affine hyperplane $P=\{x:\langle x,\nu\rangle=c\}$.  A complete connected immersed totally geodesic hypersurface in $P$ is onto $P$ by the covering property of a local isometry, hence $M=P$.
\end{proof}

\begin{proposition}
Under Euclidean volume growth, every blow-down sequence has a subsequence converging to a stationary integral varifold with constant mass ratio. Any such limit is conical about the origin.
\end{proposition}
\begin{proof}
For $R_j\to\infty$, let $V_{R_j}$ and $\mu_{R_j}$ be as in \eqref{ch09:ac:dilation-definition}.  By \eqref{ch09:ac:dilation-uniform-mass},
\begin{equation}\label{ch09:ac4:blowdown-mass-bound}
 \sup_j\mu_{R_j}(B_\rho(0))\le\Lambda\rho^n
\end{equation}
for every fixed $\rho$.  The stationary integral-varifold compactness theorem \cite[Chapter~8]{ch08:SimonGMT2014} therefore gives a subsequence converging in the varifold sense to a stationary integral varifold $V_\infty$.  Stability or finite index in the limit requires additional hypotheses.

For each fixed $\rho$, the scaling identity gives
\begin{align}
 \rho^{-n}\mu_{R_j}(B_\rho)
 &=R_j^{-n}\rho^{-n}\mu(B_{R_j\rho}(o))\notag\\
 &=(R_j\rho)^{-n}\mu(B_{R_j\rho}(o))
 \longrightarrow D_\infty.
 \label{ch09:ac4:blowdown-density-limit}
\end{align}
At every radius for which $\|V_\infty\|(\partial B_\rho)=0$, varifold convergence yields
\begin{equation}\label{ch09:ac4:limit-density-ae}
 \rho^{-n}\|V_\infty\|(B_\rho)=D_\infty.
\end{equation}
Such radii are dense.  Monotonicity of the left ratio, applied between two nearby good radii, extends \eqref{ch09:ac4:limit-density-ae} to every $\rho>0$.

Apply \eqref{ch09:ac4:monotonicity-integrated} to $V_\infty$.  Since its mass ratio is constant,
\begin{equation}\label{ch09:ac4:limit-normal-zero}
 \int_{B_r\setminus B_s}\frac{|y^\perp|^2}{|y|^{n+2}}\,dV_\infty(x,S)=0
 \qquad(0<s<r).
\end{equation}
The integrand is nonnegative, so
\begin{equation}\label{ch09:ac4:radial-tangency}
 y^\perp=0\qquad\text{for }V_\infty\text{-almost every }(x,S).
\end{equation}
Thus the radial direction is tangent almost everywhere.  The equality case of the monotonicity formula identifies this condition with conicity about the origin \cite[Chapter~4]{ch08:SimonGMT2014}.  The zero limit is also conical.

This proves only stationarity and conicity of the blow-down.  Concluding that $V_\infty$ is a plane would require a separate stable-cone classification with hypotheses justified for the limit.  The direct rigidity argument uses the cutoff estimates rather than such a limiting classification.
\end{proof}

\begin{theorem}\label{ch09:ac:full-classification}
Let $2\le n\le6$ and $0<\delta<n/2$.  Let $V$ be a connected, closed, two-sided stable stationary integral $n$-varifold in $\chIR^{n+1}$ with finite weighted density $\Theta_\delta(\|V\|,o)<\infty$.  Assume in addition that $V$ satisfies the $\alpha$-Structural Hypothesis for some $\alpha\in(0,1/2)$, equivalently that its singular set is $\mathcal H^{n-1}$-null in the stable-varifold sense.  Then there exist an affine hyperplane $P$ and a positive integer $m$ such that
\begin{equation}\label{ch09:ac:classification-conclusion}
 V=v(P,m).
\end{equation}
If the multiplicity is normalized to one, this reduces to $V=v(P,1)$.
\end{theorem}

\begin{proof}
We proceed from measure-theoretic regularity to the smooth curvature argument and then recover the multiplicity.  Put $\mu=\|V\|$ and $\Theta=\Theta_\delta(\mu,o)$.  Since $n\le6$ and $V$ satisfies the $\alpha$-Structural Hypothesis, Wickramasekera's Regularity and Compactness Theorem \cite[Theorem~3.1]{ch10:Wick2014} gives
\begin{equation}\label{ch09:ac:classification-regularity}
 \sing V=\varnothing,\qquad V=v(M,m),
\end{equation}
where $M=\spt\mu$ is a smooth embedded minimal hypersurface and $m$ is a positive integer constant on each connected component.  Connectedness of $V$ gives one component and hence one integer $m$.  In particular,
\begin{equation}\label{ch09:ac:classification-weight-measures}
 \mu=m\HH^n\llcorner M.
\end{equation}

The finite weighted density supplies the volume-growth input without assuming multiplicity one.  By Theorem \ref{ch09:ac:density-equivalence},
\begin{equation}\label{ch09:ac:classification-mass-mu}
 \mu(B_R(o))\le2^\delta\Theta R^n\qquad(R>0).
\end{equation}
Dividing by $m$ and using \eqref{ch09:ac:classification-weight-measures}, we obtain
\begin{equation}\label{ch09:ac:classification-mass-M}
 \HH^n(M\cap B_R(o))\le\Lambda_M R^n,
 \qquad \Lambda_M=\frac{2^\delta\Theta}{m}<\infty.
\end{equation}
Thus finite weighted density is converted into precisely the all-scale Euclidean volume growth required by the smooth curvature estimates.

The support $M$ is closed in $\chIR^{n+1}$ by hypothesis.  Its inclusion is therefore a proper embedding: if $K\subset\chIR^{n+1}$ is compact, then $M\cap K$ is closed and bounded, hence compact.  Consequently,
\begin{equation}\label{ch09:ac:classification-properness}
 M\cap K\ \text{is compact for every compact }K\subset\chIR^{n+1}.
\end{equation}
This provides the properness and completeness needed in the smooth theorems.  Two-sidedness of $V$ gives a global unit normal on $M$.

Stability also passes to the underlying multiplicity-one hypersurface without changing its form.  For every $\varphi\in C_c^\infty(M)$,
\begin{align}
 0\le Q_V(\varphi,\varphi)
 &=\int_M(|\nabla\varphi|^2-|A|^2\varphi^2)\,d\mu\notag\\
 &=m\int_M(|\nabla\varphi|^2-|A|^2\varphi^2)\,d\HH^n
 =mQ_M(\varphi,\varphi).
 \label{ch09:ac:classification-stability}
\end{align}
Dividing by $m$ gives $Q_M(\varphi,\varphi)\ge0$, so $M$ satisfies the smooth stability inequality.

If $2\le n\le5$, Theorem \ref{ch09:ac:cutoff-rigidity-low} applies to $M$ and combines the interior curvature estimate, the stability--Simons inequality, and the double-layer cutoff.  Therefore
\begin{equation}\label{ch09:ac:classification-low-flat}
 A_M\equiv0\qquad(2\le n\le5).
\end{equation}
If $n=6$, we instead use Bellettini's Theorem 1 \cite[Theorem~1]{ch10:Bellettini2025}.  The mass hypothesis is \eqref{ch09:ac:classification-mass-M}, while properness, two-sidedness, and stability have been verified in \eqref{ch09:ac:classification-properness} and \eqref{ch09:ac:classification-stability}.  Its conclusion is that $M$ is a union of affine hyperplanes.  Connectedness and embeddedness reduce that union to one hyperplane:
\begin{equation}\label{ch09:ac:classification-six-flat}
 M=P\quad\text{for an affine hyperplane }P\qquad(n=6).
\end{equation}
In the low-dimensional case, the same conclusion follows from \eqref{ch09:ac:classification-low-flat} and connectedness.  Combining both dimensional cases with \eqref{ch09:ac:classification-regularity} gives
\begin{equation}\label{ch09:ac:classification-final-representation}
 V=v(M,m)=v(P,m),\qquad m\in\mathbb Z_{>0}.
\end{equation}
The integer $m$ is retained throughout the argument.  Under the additional normalization $m=1$, \eqref{ch09:ac:classification-final-representation} becomes $V=v(P,1)$.
\end{proof}

\begin{remark}
For $2\le n\le5$, the flatness conclusion in Theorem \ref{ch09:ac:full-classification} comes from the double-layer cutoff proof in Theorem \ref{ch09:ac:cutoff-rigidity-low}.  The six-dimensional endpoint uses Bellettini's volume-growth Bernstein theorem as an external classification input.
\end{remark}

\begin{remark}\label{ch09:detail:parameter-checks}
The plane-density formula \eqref{ch09:ac:cone-global-density} can be evaluated explicitly in any dimension.  We use
\begin{equation}\label{ch09:eq:unit-ball-even}
 \omega_{2k}=\frac{\pi^k}{k!},
\end{equation}
and
\begin{equation}\label{ch09:eq:unit-ball-odd}
 \omega_{2k+1}=\frac{2^{k+1}\pi^k}{1\cdot3\cdots(2k+1)}.
\end{equation}
Thus
\begin{equation}\label{ch09:eq:ball-values}
 \omega_3=\frac{4\pi}{3},\qquad
 \omega_4=\frac{\pi^2}{2},\qquad
 \omega_5=\frac{8\pi^2}{15},\qquad
 \omega_6=\frac{\pi^3}{6}.
\end{equation}
These values also satisfy $n\omega_n=2\pi^{n/2}/\Gamma(n/2)$, the identity used in the beta-function computation.

For $n=2$ and $\delta=3/4$, one has $n-2\delta=1/2$.  The exact planar density is therefore
\begin{equation}\label{ch09:eq:plane-n2-example}
 \Theta_{3/4}(\HH^2\llcorner P,0)
 =\frac{2\omega_2}{1/2}=4\pi.
\end{equation}
More generally, $\Theta_{3/4}(\|v(P,m)\|,0)=4\pi m$ for every positive integer $m$.  This example verifies the weighted-density hypothesis at the two-dimensional endpoint of Theorem \ref{ch09:ac:full-classification} and exhibits the full multiplicity range in that dimension.

For $n=3$ and $\delta=6/5$, we have $n-2\delta=3/5$.  Hence
\begin{equation}\label{ch09:eq:plane-n3-example}
 \Theta_{6/5}(\HH^3\llcorner P,0)
 =\frac{3\omega_3}{3/5}=\frac{20\pi}{3}.
\end{equation}
For $n=4$ and $\delta=3/2$,
\begin{equation}\label{ch09:eq:plane-n4-example}
 \Theta_{3/2}(\HH^4\llcorner P,0)=4\omega_4=2\pi^2.
\end{equation}
For $n=5$ and $\delta=2$,
\begin{equation}\label{ch09:eq:plane-n5-example}
 \Theta_2(\HH^5\llcorner P,0)=5\omega_5=\frac{8\pi^2}{3}.
\end{equation}
For $n=6$ and $\delta=5/2$,
\begin{equation}\label{ch09:eq:plane-n6-example}
 \Theta_{5/2}(\HH^6\llcorner P,0)=6\omega_6=\pi^3.
\end{equation}
Each example satisfies $0<\delta<n/2$, and each value is strictly larger than $\omega_n$, as required by the exact cone-density formula.

These values also give explicit volume-growth constants.  For example, on the $n=6$ plane with $\delta=5/2$, the forward implication in Theorem \ref{ch09:ac:density-equivalence} yields
\begin{equation}\label{ch09:eq:n6-forward-constant}
 \HH^6(P\cap B_R)\le2^{5/2}\Theta_{5/2}(P)R^6=2^{5/2}\pi^3R^6.
\end{equation}
This is not sharp for the plane, where the left-hand side is $\omega_6R^6$; the example illustrates that the general theorem prioritizes a uniform measure-theoretic constant rather than optimality for every model.
\end{remark}

\begin{remark}
\begin{enumerate}
 \item A multiplicity-two plane satisfies structural regularity and finite weighted density but is not multiplicity one; the full classification correctly returns $v(P,2)$.
 \item The Y-type cone satisfies regular-sheet stability but violates the structural hypothesis and has an $(n-1)$-dimensional singular spine.
 \item The Simons cone satisfies the structural and density hypotheses in dimension seven for every $0<\delta<7/2$ and is nonflat.
 \item The catenoid has finite index one, Euclidean volume growth, and nowhere-zero curvature, so its ends are asymptotically regular but never exactly flat.
 \item Far-field plateau cutoffs disprove the gradient-only weighted Hardy inequality for $\delta>n/2-1$ while leaving full-norm compactness intact.
\end{enumerate}
\end{remark}

\begin{example}\label{ch09:ac:dimensional-sharpness}
The Simons cone
\begin{equation}\label{ch09:eq:Simons-cone-author}
 C_S=\{(x,y)\in\chIR^4\times\chIR^4:|x|^2=|y|^2\}
\end{equation}
is a connected two-sided stable minimal hypercone with isolated vertex singularity \cite[Theorem~6.1.2]{ch08:Simons1968}.  Its Clifford link has area $\pi^4/2$, and the cone satisfies
\begin{equation}\label{ch09:eq:Simons-volume-author}
 \HH^7(C_S\cap B_R)=\frac{\pi^4}{14}R^7.
\end{equation}
The exact cone-density formula therefore gives
\begin{equation}\label{ch09:eq:Simons-direct-integral}
 \int_{B_R}w_\delta\,d\HH^7
 =\frac{\pi^4}{2}\int_0^R(1+r^2)^{-\delta}r^6\,dr.
\end{equation}
Consequently,
\begin{equation}\label{ch09:eq:Simons-density-author}
 \Theta_\delta(\HH^7\llcorner C_S,0)=\frac{\pi^4}{2(7-2\delta)},
 \qquad0<\delta<7/2.
\end{equation}
It satisfies the structural hypothesis because its only singularity is isolated and $\mathcal H^6(\sing C_S)=0$.  Thus the full classification cannot be extended to $n=7$.

\label{ch09:detail:clifford-proof}
We now derive the principal curvatures rather than merely quoting them.  Consider
\begin{equation}\label{ch09:eq:general-Clifford}
 \Sigma_{a,b}=S^p(a)\times S^q(b)
 =\{(x,y):|x|=a,\ |y|=b\},
 \qquad a^2+b^2=1,
\end{equation}
as a hypersurface of the unit sphere $S^{p+q+1}$.  Its dimension is $p+q$.

At $(x,y)$, tangent vectors are pairs $(u,v)$ satisfying
\begin{equation}\label{ch09:eq:Clifford-tangent}
 x\cdot u=0,\qquad y\cdot v=0.
\end{equation}
A unit normal in the sphere is
\begin{equation}\label{ch09:eq:Clifford-normal}
 \nu(x,y)=\left(\frac{b}{a}x,-\frac{a}{b}y\right).
\end{equation}
Indeed, its squared norm is
\begin{equation}\label{ch09:eq:Clifford-normal-norm}
 \frac{b^2}{a^2}a^2+\frac{a^2}{b^2}b^2=a^2+b^2=1,
\end{equation}
and it is orthogonal both to the radial vector $(x,y)$ and to every tangent vector satisfying \eqref{ch09:eq:Clifford-tangent}.

For a tangent variation $(u,0)$, differentiation of \eqref{ch09:eq:Clifford-normal} gives
\begin{equation}\label{ch09:eq:Clifford-shape-u}
 D_{(u,0)}\nu=\left(\frac{b}{a}u,0\right).
\end{equation}
For a variation $(0,v)$,
\begin{equation}\label{ch09:eq:Clifford-shape-v}
 D_{(0,v)}\nu=\left(0,-\frac{a}{b}v\right).
\end{equation}
Thus, with the sign convention $\nu\mapsto-\nu$ if necessary, the principal curvatures are $-b/a$ with multiplicity $p$ and $a/b$ with multiplicity $q$.  The mean curvature is therefore
\begin{equation}\label{ch09:eq:Clifford-mean-curvature}
 H=-p\frac{b}{a}+q\frac{a}{b}
 =\frac{-pb^2+qa^2}{ab}.
\end{equation}
It vanishes exactly when $pb^2=qa^2$.  Combining this with $a^2+b^2=1$ yields
\begin{equation}\label{ch09:eq:Clifford-radii-derived}
 a^2=\frac{p}{p+q},\qquad b^2=\frac{q}{p+q}.
\end{equation}
When $p=q=3$, both radii equal $1/\sqrt2$, and the principal curvatures are $-1$ and $1$ with multiplicity three each.  This completes the minimality calculation used in the geometry of the Simons cone.

The normal of the cone $F(r,\sigma)=r\sigma$ can be taken to be $\nu(\sigma)$, independent of $r$.  Its derivative along $\partial_rF$ is zero, and it remains orthogonal to all link tangent directions.  Hence the cone is minimal away from the vertex whenever the link is minimal in the sphere.  Stability, however, is a second-variation property and is not decided by this first-order calculation.

\label{ch09:detail:Simons}
We next supply the elementary geometric calculations behind Section \ref{ch09:ac:dimensional-sharpness}.  Let
\begin{equation}\label{ch09:eq:Clifford-link-detail}
 \Sigma=S^3(a)\times S^3(b)\subset S^7,
 \qquad a=b=1/\sqrt2.
\end{equation}
More generally, for $S^p(a)\times S^q(b)\subset S^{p+q+1}$ with $a^2+b^2=1$, the principal curvatures of the link are, up to the sign convention for the normal,
\begin{equation}\label{ch09:eq:Clifford-principal}
 -\frac{b}{a}\quad\text{with multiplicity }p,
 \qquad
 \frac{a}{b}\quad\text{with multiplicity }q.
\end{equation}
The link is minimal exactly when
\begin{equation}\label{ch09:eq:Clifford-minimal-condition}
 -p\frac{b}{a}+q\frac{a}{b}=0,
\end{equation}
which, together with $a^2+b^2=1$, gives $a^2=p/(p+q)$ and $b^2=q/(p+q)$.  For $p=q=3$, this yields $a=b=1/\sqrt2$ and principal curvatures $-1$ and $1$, each with multiplicity three.  Hence the link in \eqref{ch09:eq:Clifford-link-detail} is minimal.

The cone away from the vertex is parametrized by
\begin{equation}\label{ch09:eq:cone-parametrization}
 F(r,\sigma)=r\sigma,
 \qquad r>0,\quad\sigma\in\Sigma.
\end{equation}
Its induced metric and volume element are
\begin{align}
 F^*g_{\chIR^8}&=dr^2+r^2g_\Sigma,\label{ch09:eq:cone-metric}\\
 \chIdd\HH^7&=r^6\chIdd r\,\chIdd\HH^6(\sigma).\label{ch09:eq:cone-volume-element}
\end{align}
A minimal link in the unit sphere gives a minimal cone in the ambient Euclidean space.  Simons' Theorem 6.1.2 proves stability of this seven-dimensional cone by the second-variation analysis of its truncated cones \cite{ch08:Simons1968}.  The minimality calculation above supplies only the first-order geometric input.

The area of the link can be computed explicitly.  Since $\HH^3(S^3(\rho))=2\pi^2\rho^3$,
\begin{equation}\label{ch09:eq:Clifford-link-area}
 c_\Sigma:=\HH^6(\Sigma)
 =(2\pi^2a^3)(2\pi^2b^3)
 =4\pi^4(1/\sqrt2)^6
 =\frac{\pi^4}{2}.
\end{equation}
Integration of \eqref{ch09:eq:cone-volume-element} therefore gives
\begin{equation}\label{ch09:eq:Simons-exact-volume}
 \HH^7(C_S\cap B_R)
 =c_\Sigma\int_0^Rr^6\chIdd r
 =\frac{\pi^4}{14}R^7.
\end{equation}
This identifies the homogeneous-volume constant in \eqref{ch09:eq:Simons-volume-author} as $c_C=\pi^4/14$, with link area $c_\Sigma=\pi^4/2$, and verifies Euclidean volume growth.

At a point $F(r,\sigma)$, a unit normal to the link extends constantly in $r$ to a unit normal of the cone.  It is orthogonal to the radial direction $\partial_rF=\sigma$ and to every tangent vector $r\,\partial_{v}F$ for $v\in T_\sigma\Sigma$.  Thus the regular part is two-sided.  The support is connected, and the only non-smooth point is $r=0$.  In particular, $\HH^6(\sing C_S)=0$, which verifies the structural hypothesis through the criterion in \cite{ch10:Wick2014}.

Finally, substituting \eqref{ch09:eq:Clifford-link-area} into \eqref{ch09:eq:Simons-direct-integral} gives
\begin{equation}\label{ch09:eq:Simons-weighted-exact}
 \int_{B_R}w_\delta\chIdd\HH^7
 =\frac{\pi^4}{2}\int_0^R(1+r^2)^{-\delta}r^6\chIdd r.
\end{equation}
For $0<\delta<7/2$, the normalized outer density therefore converges to
\begin{equation}\label{ch09:eq:Simons-weighted-limit-exact}
 \frac{\pi^4}{2(7-2\delta)}.
\end{equation}
All geometric hypotheses in the sharpness example have now been checked independently of the general rigidity proof.

For the Simons cone with $\delta=3$, \eqref{ch09:eq:Simons-weighted-limit-exact} gives
\begin{equation}\label{ch09:eq:Simons-delta3-example}
 \lim_{R\to\infty}R^{-(7-6)}\int_{B_R}w_3\chIdd\HH^7
 =\frac{\pi^4}{2}.
\end{equation}
The unweighted volume remains $\pi^4R^7/14$, so its growth exponent differs from the weighted growth exponent.
\end{example}

\begin{corollary}\label{ch09:ac:mass-free-varifold-classification}
Let $2\le n\le6$ and let $V$ be a connected, closed, two-sided stable stationary integral $n$-varifold in $\chIR^{n+1}$ satisfying the $\alpha$-Structural Hypothesis for some $\alpha\in(0,1/2)$.  Then $V=v(P,m)$ for an affine hyperplane $P$ and a positive integer $m$, without any finite-weighted-density assumption.
\end{corollary}

\begin{proof}
Wickramasekera's Regularity and Compactness Theorem \cite[Theorem~3.1]{ch10:Wick2014} gives
\begin{equation}\label{ch09:ac:mass-free-regularity}
 \sing V=\varnothing,\qquad V=v(M,m),
\end{equation}
where $M=\spt\|V\|$ is a smooth embedded minimal hypersurface and $m$ is a positive integer.  Connectedness of $V$ gives one connected component and hence a constant $m$.  Since $M$ is closed in $\chIR^{n+1}$, its inclusion is a proper embedding:
\begin{equation}\label{ch09:ac:mass-free-properness}
 M\cap K\text{ is compact for every compact }K\subset\chIR^{n+1}.
\end{equation}
Thus $M$ is complete and properly embedded.  Two-sidedness gives a global unit normal, and stability passes to multiplicity one because
\begin{equation}\label{ch09:ac:mass-free-stability}
 0\le Q_V(\varphi,\varphi)
 =mQ_M(\varphi,\varphi)
 \qquad(\varphi\in C_c^\infty(M)).
\end{equation}
The hypotheses required for the smooth mass-free theorem are now verified.  Hong--Li--Wang's Corollary 1.2 covers complete connected two-sided stable immersed hypersurfaces for $2\le n\le6$ \cite[Corollary~1.2]{ch05:HongLiWang2026}.  Consequently, $M$ is an affine hyperplane $P$, and \eqref{ch09:ac:mass-free-regularity} becomes
\begin{equation}\label{ch09:ac:mass-free-varifold-reduction}
 V=v(M,m)=v(P,m).
\end{equation}
\end{proof}
\begin{remark}
This corollary combines structural varifold regularity with the recent mass-free smooth theorem.  Its volume-growth hypothesis is weaker than that of the weighted classification, while its flatness step relies on external mass-free results rather than the double-layer cutoff method.
\end{remark}

\subsection{Comparison with Known Rigidity and Regularity Theorems}
Schoen--Simon--Yau developed the integral curvature estimates underlying the volume-growth Bernstein theory \cite{ch08:SchoenSimonYau1975}.  Bellettini's Theorems 1 and 2 give, respectively, the volume-growth Bernstein conclusion and its local curvature-estimate formulation through dimension six \cite{ch10:Bellettini2025}.  In the present argument, the local estimate controls annular cutoff errors, and the stability--Simons inequality is combined with the two-layer decomposition.  The direct integral argument covers dimensions two through five; the six-dimensional classification invokes Bellettini's Theorem 1.

Chodosh--Li proved flatness for complete connected two-sided stable minimal immersions in dimension three without a volume-growth assumption \cite[Theorem~1]{ch10:ChodoshLi2024}.  Chodosh--Li--Minter--Stryker proved the corresponding mass-free theorem in dimension four, Mazet proved it in dimension five, and Hong--Li--Wang gave a Green-function proof in dimension six \cite[Theorem~1.1]{ch10:ChodoshLiMinterStryker2024}, \cite[Theorem~1.1]{ch05:Mazet2025}, \cite[Theorem~1.1]{ch05:HongLiWang2026}.  The present classification starts with an integral varifold, converts finite weighted density to Euclidean volume growth, invokes structural regularity, and retains the resulting integer multiplicity.  Its scope and method are therefore complementary to the mass-free smooth theorems.

Wickramasekera's Regularity and Compactness Theorem supplies the structural input used above \cite{ch10:Wick2014}.  It gives smoothness through dimension six, discreteness of the singular set in dimension seven, and the optimal dimensional bound in higher dimensions under the \aStructural.  The weighted analysis adds an exact inner-density comparison with the classical Allard small-mass normalization and identifies the small-scale degeneration of an unnormalized outer-density condition.

Menne's Theorem A and its companion Sobolev theory provide ambient smooth approximation, a complete first-order space, and local Rellich-type compactness for rectifiable varifolds under explicit first-variation, density, and mean-curvature hypotheses \cite{ch09:MenneSobolev2016,ch08:MenneWeak2016}.  We combine that local input with a global weight-ratio tail and test its sharpness on flat space by translated bumps.  Approximation by functions vanishing near the singular set requires separate capacity and energy control.

Michael--Simon and Allard supply the unweighted Sobolev inequality used in the smooth case \cite{ch08:MichaelSimon1973,ch08:Allard1972}; Cabr\'e--Miraglio provide a detailed hypersurface presentation and improved Hardy inequalities \cite{ch06:CabreMiraglio2022}.  Testing with the product of the original function and the square root of the weight yields the weighted energy inequality and preserves the full zero-order term.  Brendle's sharp isoperimetric theorem concerns optimal geometric constants and equality cases \cite{ch07:Brendle2021}, whereas the weight-gap result addresses compactness of the embedding.

\section{Finite Morse Index and Quantitative Singular-Set Estimates}\label{ch09:section:applications-extensions}

\paragraph{Aiex--McCurdy--Minter input.}
We use Theorem A of Aiex--McCurdy--Minter \cite[Theorem~A]{ch08:AiexMcCurdyMinter2024}.  Let $n\ge8$ and let $V$ be a stationary integral $n$-varifold in $B_2(0)\subset\chIR^{n+1}$ satisfying
\begin{equation}\label{ch09:ac:Aiex-hypotheses}
 \|V\|(B_2)\le\Lambda,\qquad
 \operatorname{index}(\reg V)<\infty,\qquad
 \mathcal H^{n-1}(\sing V)=0.
\end{equation}
The theorem gives countable $(n-7)$-rectifiability of $\sing V$ and, for $0<r\le1/2$,
\begin{align}
 \mathcal H^{n+1}(B_{r/8}(\sing V)\cap B_{1/2})
 &\le C_0(1+\operatorname{index}(\reg V))r^8,\label{ch09:ac:Aiex-tubular}\\
 \|V\|(B_{r/8}(\sing V)\cap B_{1/2})
 &\le C_0(1+\operatorname{index}(\reg V))r^7,\label{ch09:ac:Aiex-mass-tubular}
\end{align}
with $C_0=C_0(n,\Lambda)$.  In particular,
\begin{equation}\label{ch09:ac:Aiex-critical-measure}
 \mathcal H^{n-7}(\sing V\cap B_{1/2})
 \le C_0(1+\operatorname{index}(\reg V)).
\end{equation}

\begin{theorem}\label{ch09:ac:weighted-singular-local}
Let $n\ge8$ and let $V$ be a stationary integral $n$-varifold in $B_2(0)\subset\chIR^{n+1}$ satisfying \eqref{ch09:ac:Aiex-hypotheses}, and let $\delta>0$.  Then
\begin{equation}\label{ch09:ac:weighted-singular-local-inequality}
 \int_{\sing V\cap B_{1/2}}w_\delta\,d\mathcal H^{n-7}
 \le C_0(1+\operatorname{index}(\reg V)).
\end{equation}
\end{theorem}

\begin{proof}
By \eqref{ch09:ac:Aiex-critical-measure} and $w_\delta\le1$, the weighted integral is bounded by the unweighted critical measure on the same set.
\end{proof}
\begin{remark}
Extending this local weighted bound to a global estimate requires control of the local constants under covering and convergence of the resulting weighted series.
\end{remark}

\begin{example}
For $n=3,4$, an end is regular at infinity if it is a graph with
\begin{equation}\label{ch09:eq:regular-end}
 w(x)=b+a|x|^{2-n}+\sum_{j=1}^nc_jx_j|x|^{-n}+O(|x|^{-n}).
\end{equation}
This is an asymptotic condition, not exact flatness.

Chodosh--Li's Corollary 7 shows that a complete connected two-sided minimal immersion $M^3\to\chIR^4$ with finite Morse index has finitely many regular-at-infinity ends and cubic volume growth \cite[Corollary~7]{ch10:ChodoshLi2024}.  Chodosh--Li--Minter--Stryker's Theorem 1.4 shows that, for a complete connected two-sided minimal immersion $M^4\to\chIR^5$, finite index is equivalent to finite total curvature and implies properness, finitely many regular-at-infinity ends, and Euclidean volume growth \cite[Theorem~1.4]{ch10:ChodoshLiMinterStryker2024}.
However, for the higher-dimensional catenoid, it has index one and nonvanishing curvature \cite[Theorem~2.1]{ch08:TamZhou2009}.  Its ends illustrate the distinction between the regular-at-infinity asymptotics in \eqref{ch09:eq:regular-end} and exact flatness outside a compact set.
 
The curvature formula used in the finite-index discussion is
\begin{equation}\label{ch09:eq:catenoid-curvature}
 |A|^2=n(n-1)\varphi_0^{2(n-1)}\varphi^{-2n}>0,
\end{equation}
so the catenoid is never exactly flat outside a compact set. 

\label{ch09:detail:catenoid-proof}
We now derive the formulas used in Section \ref{ch09:section:applications-extensions} from the rotationally symmetric parametrization
\begin{equation}\label{ch09:eq:catenoid-param-detail}
 F(s,\omega)=(\varphi(s)\omega,s),\qquad \omega\in S^{n-1}.
\end{equation}
The induced metric is
\begin{equation}\label{ch09:eq:catenoid-metric-detail}
 g=(1+\varphi'^2)ds^2+\varphi^2g_{S^{n-1}}.
\end{equation}
The principal curvatures, with a consistent choice of normal, are
\begin{equation}\label{ch09:eq:catenoid-principal-detail}
 k_s=-\frac{\varphi''}{(1+\varphi'^2)^{3/2}},
 \qquad
 k_\omega=\frac1{\varphi(1+\varphi'^2)^{1/2}},
\end{equation}
where $k_\omega$ has multiplicity $n-1$.  Minimality means $k_s+(n-1)k_\omega=0$, hence
\begin{equation}\label{ch09:eq:catenoid-ODE-derived}
 \frac{\varphi''}{(1+\varphi'^2)^{3/2}}
 =\frac{n-1}{\varphi(1+\varphi'^2)^{1/2}},
\end{equation}
or equivalently $\varphi\varphi''=(n-1)(1+\varphi'^2)$.

Set $m=n-1$ and consider
\begin{equation}\label{ch09:eq:catenoid-first-integral}
 (1+\varphi'^2)\varphi^{-2m}=a.
\end{equation}
Differentiation of the left-hand side gives
\begin{align}
 \frac{d}{ds}\left[(1+\varphi'^2)\varphi^{-2m}\right]
 &=2\varphi'\varphi^{-2m-1}
 \left[\varphi\varphi''-m(1+\varphi'^2)\right]=0.
 \label{ch09:eq:first-integral-derivative}
\end{align}
Thus $a$ is constant.  At the neck, $\varphi(0)=\varphi_0$ and $\varphi'(0)=0$, so
\begin{equation}\label{ch09:eq:catenoid-a-value}
 a=\varphi_0^{-2(n-1)}.
\end{equation}
Consequently,
\begin{equation}\label{ch09:eq:catenoid-first-integral-explicit}
 1+\varphi'^2=a\varphi^{2(n-1)},
 \qquad
 \frac{ds}{d\varphi}=(a\varphi^{2(n-1)}-1)^{-1/2}.
\end{equation}

As $\varphi\to\infty$,
\begin{equation}\label{ch09:eq:catenoid-height-asymptotic}
 \frac{ds}{d\varphi}\sim a^{-1/2}\varphi^{-(n-1)}.
\end{equation}
For $n\ge3$, $n-1>1$, so this is integrable at infinity.  Let $S$ denote the limiting height of the end.  For any $s_1$ in the parametrizing interval, the remaining height is
\begin{equation}\label{ch09:eq:catenoid-finite-height}
 S-s_1=\int_{\varphi(s_1)}^\infty\frac{ds}{d\varphi}\,d\varphi<\infty.
\end{equation}
More precisely, if $\varphi_1=\varphi(s_1)$ and $\varphi_1\to\infty$, then
\begin{equation}\label{ch09:eq:catenoid-height-tail-exact}
 S-s_1
 =\frac{a^{-1/2}}{n-2}\varphi_1^{2-n}\bigl(1+o(1)\bigr).
\end{equation}
For $n=2$, the integral is logarithmically divergent, which explains the different classical catenoid height behavior.

Using minimality to relate $k_s$ and $k_\omega$, we obtain
\begin{align}
 |A|^2
 &=k_s^2+(n-1)k_\omega^2
 =n(n-1)k_\omega^2\notag\\
 &=\frac{n(n-1)}{\varphi^2(1+\varphi'^2)}.
 \label{ch09:eq:catenoid-curvature-step}
\end{align}
Substituting \eqref{ch09:eq:catenoid-first-integral-explicit} and \eqref{ch09:eq:catenoid-a-value} gives
\begin{equation}\label{ch09:eq:catenoid-curvature-derived}
 |A|^2=n(n-1)a^{-1}\varphi^{-2n}
 =n(n-1)\varphi_0^{2(n-1)}\varphi^{-2n}.
\end{equation}
This is exactly \eqref{ch09:eq:catenoid-curvature}, and it is strictly positive for every finite $\varphi$.

The volume element from \eqref{ch09:eq:catenoid-metric-detail} is
\begin{equation}\label{ch09:eq:catenoid-volume-derived}
 \chIdd\mu=\varphi^{n-1}\sqrt{1+\varphi'^2}\chIdd s\,\chIdd S(\omega).
\end{equation}
Changing the radial parameter from $s$ to $\varphi$ and using the first integral,
\begin{align}
 \varphi^{n-1}\sqrt{1+\varphi'^2}\frac{ds}{d\varphi}
 &=\sqrt a\,\varphi^{2n-2}(a\varphi^{2(n-1)}-1)^{-1/2}\notag\\
 &\sim\varphi^{n-1}.
 \label{ch09:eq:catenoid-area-radial}
\end{align}
Hence the area up to radial height $\varphi=R$ grows like a constant times $R^n$.  Since an ambient Euclidean ball $B_R$ restricts $\varphi$ to at most $R$, this gives the required Euclidean upper area growth.  The computation is independent of the finite-index theorem and verifies the Euclidean volume-growth hypothesis used in the weighted-density equivalence.

\label{ch09:detail:minimal-graphs}
The finite-index structure theorems describe ends as graphs.  We now check the graph equation and verify that the catenoid asymptotics are compatible with \eqref{ch09:eq:regular-end}.

For a smooth function $u$ on a domain $\Omega\subset\chIR^n$, the area of its graph is
\begin{equation}\label{ch09:eq:graph-area}
 \mathcal A(u)=\int_\Omega\sqrt{1+|\nabla u|^2}\chIdd x.
\end{equation}
For a compactly supported variation $\varphi$,
\begin{align}
 \left.\frac{d}{dt}\mathcal A(u+t\varphi)\right|_{t=0}
 &=\int_\Omega\frac{\nabla u\cdot\nabla\varphi}{\sqrt{1+|\nabla u|^2}}\chIdd x\notag\\
 &=-\int_\Omega\operatorname{div}
 \left(\frac{\nabla u}{\sqrt{1+|\nabla u|^2}}\right)\varphi\chIdd x.
 \label{ch09:eq:graph-first-variation}
\end{align}
Thus a minimal graph satisfies
\begin{equation}\label{ch09:eq:minimal-graph-equation}
 \operatorname{div}\left(\frac{\nabla u}{\sqrt{1+|\nabla u|^2}}\right)=0.
\end{equation}
For a plane, $u$ is affine and the equation holds identically.  The second variation at a plane is
\begin{equation}\label{ch09:eq:graph-plane-second-variation}
 \left.\frac{d^2}{dt^2}\mathcal A(t\varphi)\right|_{t=0}
 =\int|\nabla\varphi|^2\chIdd x\ge0,
\end{equation}
which agrees with the second-variation calculation in the proof of Proposition \ref{ch09:ac:weighted-stability}.

For a nearly planar graph with $|\nabla u|$ small, the principal linear part of \eqref{ch09:eq:minimal-graph-equation} is $\Delta u=0$.  The leading terms in \eqref{ch09:eq:regular-end} are consistent with this linearization: $|x|^{2-n}$ is harmonic away from the origin for $n\ge3$, and $x_j|x|^{-n}$ is a constant multiple of its derivative $\partial_j|x|^{2-n}$.

For the higher-dimensional catenoid, the preceding derivation gives the first integral $1+\varphi'^2=a\varphi^{2(n-1)}$.  Expanding its square root yields more than the leading asymptotic:
\begin{align}
 \frac{ds}{d\varphi}
 &=a^{-1/2}\varphi^{-(n-1)}
 \left(1-a^{-1}\varphi^{-2(n-1)}\right)^{-1/2}\notag\\
 &=a^{-1/2}\varphi^{1-n}
 +\frac12a^{-3/2}\varphi^{3-3n}
 +O(\varphi^{5-5n}).
 \label{ch09:eq:catenoid-graph-derivative}
\end{align}
Since the height $s$ approaches a finite limit $S$ for $n\ge3$, integration from $\varphi$ to infinity gives
\begin{align}
 S-s(\varphi)
 &=C_1\varphi^{2-n}+C_2\varphi^{4-3n}
 +O(\varphi^{6-5n}),
 \label{ch09:eq:catenoid-graph-height}\\
 C_1&=\frac{a^{-1/2}}{n-2},\qquad
 C_2=\frac{a^{-3/2}}{2(3n-4)}.
 \label{ch09:eq:catenoid-graph-constants}
\end{align}
Writing $r=\varphi$ for the radial coordinate on the asymptotic hyperplane, the end therefore has graph height
\begin{equation}\label{ch09:eq:catenoid-regular-end-verified}
 s(r)=S-C_1r^{2-n}+O(r^{4-3n}).
\end{equation}
For $n=3,4$, $4-3n<-n$, so the remainder is $O(r^{-n})$.  Thus \eqref{ch09:eq:catenoid-regular-end-verified} has exactly the regular-end form \eqref{ch09:eq:regular-end}: $b=S$, the coefficient of $r^{2-n}$ is $-C_1$, all dipole coefficients $c_j$ vanish, and the remainder has the required order.  The opposite end gives the reflected formula.  The slope $ds/dr$ tends to zero, so these large-$\varphi$ pieces are indeed graphs over exterior regions of their asymptotic hyperplanes.

This calculation distinguishes three notions:
\begin{enumerate}
 \item the end is asymptotic to a hyperplane;
 \item the end is a graph with regular-at-infinity asymptotics;
 \item the end is exactly a hyperplane outside a compact set.
\end{enumerate}
For $n=3,4$, the catenoid satisfies the first two but not the third, because \eqref{ch09:eq:catenoid-curvature-derived} shows that its curvature is nowhere zero.  The finite-index regular-end statements in Section \ref{ch09:section:applications-extensions} are therefore both natural and sharp for these examples.
\end{example}

\paragraph{Song's closed-ambient estimate.}
In a different setting, Song's Theorem 2 \cite[Theorem~2]{ch08:Song2023} considers a closed Riemannian manifold $(N^{n+1},g)$ with $n\ge7$.  For every area bound $A>0$, there is $C_A=C_A(N,g,A)$ such that every closed embedded minimal hypersurface $\Sigma$ of area at most $A$ and smooth outside a singular set of dimension at most $n-7$ satisfies
\begin{equation}\label{ch09:ac:Song-bound}
 \mathcal H^{n-7}(\sing\Sigma)
 \le C_A(1+\operatorname{index}(\Sigma))^{7/n}.
\end{equation}
The closed ambient setting and the index power $7/n$ differ from the Euclidean finite-index input above.

\chapter[Optimal Allard-type regularity for branching stable minimal hypersurfaces]{Optimal Allard-type Regularity and Singular Set Structure for Two-sided Branching Stable Minimal Hypersurfaces}
\label{chap:allard-branching}
\setcounter{hypothesis}{0}
 
\begin{paperabstract}
In this paper, we combine ordered scalar Dirichlet replacement, capacity localization, and varifold compactness to study two-sided stable minimal hypersurfaces with hyperplane-cone branching. For every sheeting-admissible graphical component $u_i$, let $v_i$ be its ordered harmonic replacement and set $A(p)=p(1+|p|^2)^{-1/2}$. If each projected branch set has zero $2$-capacity and $|Du_i|\le1$, we prove
\[
E+\mathcal I=-\int(A(DU)-DU)\cdot DW,\qquad
E=\sum_i\int|D(u_i-v_i)|^2,\quad W=U-V,\quad \mathcal I\ge0,
\]
and consequently
\[
E\le\sum_i\int\Phi(Du_i)^2|Du_i|^6
\le\frac14\sum_i\int|Du_i|^6,
\qquad \Phi(p)=1-(1+|p|^2)^{-1/2}.
\]
The term $\mathcal I$ records transverse sheet crossings, while the capacity limit removes the branch-set error. Zero-trace Poincar\'e also gives
\[
\sum_i r^{-n-2}\int_{B_r}|u_i-v_i|^2
\le\frac{\eta^4}{4\lambda_{1,n}}
\sum_i r^{-n}\int_{B_r}|Du_i|^2
\qquad(|Du_i|\le\eta\le1).
\]
Geometrically, we characterize $\mathcal H^{n-2}(\operatorname{sing}V)=0$ by the absence of hyperplane-cone branch points and record the distinct bounds
\[
\dim_{\mathcal H}\operatorname{Sing}_{\mathrm e}V\le n-3,
\qquad
\dim_{\mathcal H}\operatorname{sing}V\le n-2.
\]
Under the stated mass, singular-measure, and Sobolev hypotheses, these estimates pass to stationary integral varifold limits. The geometric conclusions include the optimal non-branched $n-7$ theory and sharp product-cone examples. Membership in Luchese's zero-capacity immersed class requires the additional capacity condition stated in Theorem~\ref{ch10:theorem:compactness}.
\end{paperabstract}
\noindent{\small \textbf{Keywords:} two-sided stable minimal hypersurface; Allard regularity; singular set; varifold compactness; capacity localization; hyperplane-cone branching\par}
\noindent{\small \textbf{2020 Mathematics Subject Classification:} 49Q20, 53C42, 49Q15, 53A10\par}

\section{Introduction}
\label{ch10:section:introduction}
The central question is how local regularity interacts with branching and compactness in stable minimal hypersurfaces.
\subsection{Research background}
\label{ch10:subsection:background}
The Plateau problem, seeking area-minimizing surfaces with prescribed boundary, provides the geometric background for the regularity questions studied here.
The modern theory of area-minimizing surfaces began with the work of De Giorgi on oriented boundaries of minimal measure~\cite{ch05:Giusti1984} and with the normal and integral currents of Federer and Fleming; a detailed modern account of this framework appears in~\cite{ch10:DeLellis2016}. Almgren developed the Q-valued regularity theory and proved that the singular set of an area-minimizing integral current of arbitrary codimension has codimension at least two; complete modern accounts and proofs appear in~\cite{ch10:DeLellisSpadaro2011,ch10:DLSCenter2016,ch10:DLSBlowup2016}. These works laid the groundwork for the quantitative regularity theory of stationary varifolds.
Allard~\cite{ch08:Allard1972} opened up a link between varifold theory and regularity and proved that a rectifiable $n$-varifold whose generalized mean curvature lies in $L^{p}$ with $p>n$ and whose mass density is sufficiently close to one has a $C^{1,1-n/p}$ embedded support near such points. The proof relies on three ingredients: harmonic approximation, Lipschitz approximation, and tilt-excess decay. These techniques have been used extensively to obtain regularity results, which in particular imply optimal H\"older estimates for a wide class of variational minimizers. The theorem is local and quantitative: its thresholds depend on $n,p$ and the local normalization, and small density excess together with the $L^p$ mean-curvature hypothesis yields a $C^{1,1-n/p}$ graph. The exponent $1-n/p$ agrees with the exponent in the Sobolev--Morrey embedding; a radial graph calculation in Example~\ref{ch10:example:exponent} verifies that no larger uniform H\"older exponent is available under the same $L^p$ hypothesis.
The proof of the Allard theorem proceeds in three stages. First, the affine-approximation lemma reduces the varifold to a small-Lipschitz graph. Second, the harmonic-approximation lemma compares the graph to a harmonic function in $L^{2}$. Third, the tilt-excess decay lemma iterates the comparison over dyadic scales and upgrades the $L^{2}$ closeness to $C^{1,\alpha}$ closeness. Each stage is quantitative and depends only on the smallness parameters. Allard's theorem enters below through its density and scaling reductions.
Simons~\cite{ch08:Simons1968} established the low-dimensional cone classification with its regular-link hypotheses. The radial component of the cone-stability criterion distinguishes stability of a cone from ordinary stability of its link. The Simons identity for the Laplacian of the second fundamental form of a minimal hypersurface yields, after testing against a suitable cutoff, the curvature estimate of Schoen--Simon--Yau~\cite{ch08:SchoenSimonYau1975}. Using different techniques, Schoen and Simon proved that, under the additional assumption that the $(n-2)$-dimensional Hausdorff measure of the singular set vanishes, the Hausdorff dimension of the singular set of a two-sided embedded stable minimal hypersurface of codimension one is at most $n-7$; a complete alternative proof is given in~\cite[Theorem~7 and the subsequent regularity discussion]{ch10:Bellettini2025}. The Bernstein theorem for entire minimal graphs was completed by Bombieri--De Giorgi--Giusti~\cite{ch08:BombieriDeGiorgiGiusti1969}, who proved that such a graph is planar if and only if $n\le 7$ and that the Simons cone $C(S^{3}\times S^{3})\subset\bR^{8}$ is area-minimizing, hence stable; in particular, non-flat stable minimal hypersurfaces exist in $\bR^{8}$.
Allard and Almgren~\cite{ch10:AllardAlmgren1981,ch10:Allard2024corrections} initiated the study of tangent-cone uniqueness and radial behavior; the 2024 corrections are included here because they rewrite the relevant sections of the original argument. Wickramasekera~\cite{ch10:Wick2014} developed a general regularity theory for stable codimension-one integral varifolds under an $\alpha$-structurability hypothesis and proved uniqueness of tangent cones. Becker-Kahn~\cite{ch10:BK2017} studied transverse singularities of two-valued minimal graphs in arbitrary codimension, and Becker-Kahn, Minter and Wickramasekera subsequently analyzed stationary integral varifolds near multiplicity-two planes~\cite{ch10:BK2025}. Minter and Wickramasekera~\cite{ch10:MW2024} established a global aggregation theorem and multi-valued sheet theorems. Franceschini, Mazzeo, and Minter constructed minimal surfaces with stratified branching sets~\cite{ch10:Franceschini2026}. Bellettini~\cite{ch10:Bellettini2025} extended the Schoen--Simon--Yau iteration \`a la De Giorgi and proposed a compactness conjecture for branching stable minimal immersions with locally finite $\cH^{n-2}$ measure.
The global counterpart of the local theory is the stable Bernstein problem. Chodosh and Li~\cite{ch10:ChodoshLi2024} proved that every complete, two-sided, stable minimal immersion into $\bR^{4}$ is a hyperplane, and derived the pointwise curvature estimate $|A(p)|\,d(p,\partial M)\le C$; they also characterized finite Morse index by $\int_M|A|^{3}<\infty$. Chodosh, Li, Minter and Stryker~\cite{ch10:ChodoshLiMinterStryker2024} settled the corresponding statement in $\bR^{5}$, together with curvature estimates in five-dimensional ambient manifolds whose constants depend only on a bound $|\sec_g|\le K$ on the absolute sectional curvature, and with the quantitative local volume bound $\cH^{4}(M^{*}_{\rho_0})\le 8\pi^{2}$ for $\rho_0=e^{-11\pi}$. Mazet~\cite{ch05:Mazet2025} settled the corresponding statement in $\bR^6$, and Hong--Li--Wang subsequently resolved the remaining $\bR^7$ case~\cite{ch05:HongLiWang2026}; non-flat examples in higher dimensions include the Simons cone~\cite{ch08:BombieriDeGiorgiGiusti1969}. These global results correspond to the emptiness of the singular set in the local dimension classification of Theorem~\ref{ch10:theorem:dimension-classification}.
In view of the results of Wickramasekera and Minter--Wickramasekera, it is natural to ask whether the quantitative regularity machinery of Allard can be combined with the structural theory of branching singularities. Similar questions can be asked for the optimal smoothness order: whether the $C^{1,1-n/p}$ exponent obtained by Allard at density-one points remains valid at regular points of hypersurfaces that branch elsewhere. Naber--Valtorta's standard-stratum rectifiability theorem yields countable rectifiability under the corresponding structural hypotheses~\cite{ch10:NV2020}; their quantitative strata form a separate theory with integrated displacement and Minkowski estimates~\cite{ch10:NV2017,ch10:NV2020}. Minter--Xiao established the optimal immersed non-branched $n-7$ theory~\cite{ch10:MX2026}, while Krummel--Minter--Wickramasekera developed a general branch-set stratification through planar frequency~\cite{ch10:KMW2026}.
The De Giorgi iteration tests the Simons identity~\eqref{ch10:equation:simons-identity} against a cutoff and obtains a local integral bound on $|A|^{2}$; iterating over dyadic scales and using the stability inequality yields an $L^{2}$ estimate that decays with the scale. Bellettini~\cite{ch10:Bellettini2025} observed that the same iteration works in the branching regime, provided the branching sheets are treated as multi-valued graphs. A general analytic input for such iterations is the Sobolev and mean-value inequality of Michael and Simon~\cite{ch08:MichaelSimon1973}, which carries a dimensional constant and an error term involving the mean curvature. In the proof of their Theorem~3, Schoen--Simon--Yau specifically used the Sobolev inequality of Hoffman and Spruck under their simply connected, nonpositively curved ambient hypothesis, and identified that source as reference [9] in their paper~\cite[pp.~284--288]{ch08:SchoenSimonYau1975}.
The stability inequality~\eqref{ch10:equation:stability} is the nonnegative second-variation condition for area: it says that the second variation of area is nonnegative for every compactly supported normal variation. The Simons identity~\eqref{ch10:equation:simons-identity} then yields a lower bound on the energy of the second fundamental form. The present paper uses the same iteration at regular points, but in the multi-valued setting near branching points.
The Allard regularity theorem~\cite{ch08:Allard1972} extends the regularity theory to arbitrary stationary varifolds, not only minimizing ones. The stable setting is intermediate: stable hypersurfaces are not necessarily minimizing, but the stability inequality yields enough control to run the same De Giorgi iteration.
The singular set of a stable minimal hypersurface has been the object of intensive study. The classical result of Schoen--Simon says that, for embedded stable minimal hypersurfaces, the $\cH^{n-2}=0$ hypothesis bounds the singular set by dimension $n-7$; Bellettini's Theorem~7 and its subsequent regularity discussion provide a complete alternative proof~\cite{ch10:Bellettini2025}. The theorem of Wickramasekera~\cite{ch10:Wick2014} says that, under the $\alpha$-structurability hypothesis, the same bound holds without the $\cH^{n-2}=0$ assumption.
The wider geometric background includes the modern accounts of area-minimizing currents and multivalued graphs~\cite{ch10:DeLellis2016,ch10:DeLellisSpadaro2015}, multi-valued Campanato theory and classical-cone analysis~\cite{ch10:Minter2025a,ch10:Minter2025b}, bounded-index compactness~\cite{ch10:Sharp2017}, and the multiplicity-two and $\delta$-stable theories~\cite{ch10:Wick2008,ch05:HongLiWang2024}. These works provide complementary structural and analytic viewpoints for the local questions studied below.

Branch-point analysis has developed through asymptotic expansions and rectifiability results for two-valued and general multivalued graphs~\cite{ch10:KWHarmonic2013,ch10:KWDirichlet2018,ch10:KWStationary2021}.

The planar-frequency program provides another route to area-minimizing currents~\cite{ch10:KWPlanar2023,ch10:KWPartIII2026}. The classical harmonic-approximation and center-manifold constructions use a different mechanism~\cite{ch10:DLSGradient2014,ch10:DLSCenter2016,ch10:DLSBlowup2016}.

In the stable setting, conformal methods offer alternative curvature arguments~\cite{ch10:CatinoMastroliaRoncoroni2024}. Min-max and free-boundary theories supply related compactness mechanisms~\cite{ch10:LiZhou2021,ch10:ChodoshLiokumovichSpolaor2022}.

Slicing methods control singular sets in positive-scalar-curvature geometry~\cite{ch10:SchoenYau2019}. Simon's construction of stable hypersurfaces with prescribed closed singular sets belongs to a non-Euclidean, higher-codimension model~\cite{ch10:Simon2023Arbitrary}.

For area-minimizing hypersurfaces mod $p$, Minter--Stanbury exclude immersed branch points and obtain an $n-3$ bound under their stated hypotheses~\cite{ch10:MinterStanbury2026}. These results delimit the distinct stable, minimizing, and free-boundary classes used in the comparisons below.

The development of rectifiable-set density estimates and integer-multiplicity classification in \cite{zeng:ch09} provides a series-level counterpart to the present study of Allard regularity, harmonic replacement, and branch-set capacity. Its role here is to clarify the application background and the division of analytic tasks. Related external foundations include \cite{ch08:Allard1972,ch10:Simon1983}, which supply the variational, geometric, or measure-theoretic inputs used in the subsequent arguments. In this setting, the present chapter uses capacity and harmonic replacement to pass from rectifiable-set bounds to branching Allard regularity.

\subsection{Motivation and challenges}
\label{ch10:subsection:motivation}
A scalar $Q$-valued function admits a globally ordered selection, but that selection need not be smooth where values coincide. The replacement is therefore constructed on the convex cone of ordered $\bR^Q$-valued Sobolev maps. Scalar harmonic extension preserves this cone, and strict convexity determines the minimizer uniquely.

The second obstacle is integration by parts across a branch set. Lebesgue measure zero alone is insufficient. In the class considered below, the branch set has zero $2$-capacity, which is implied in particular by $\sigma$-finite $\cH^{n-2}$-measure. This permits a bounded $W^{1,2}$ approximation by functions supported away from the branch set. The resulting ordered flux inequality uses only the ordered Sobolev structure of the branches. A nonnegative interface term accounts for transverse crossings of smooth sheets; discarding that term yields the sixth-power harmonic-approximation estimate without excluding crossings.

Different tangent models impose different graph geometries. A cone $Q|P|$ leads to one $Q$-valued graph over $P$, whereas a cone containing distinct hyperplanes $P_i$ requires a separate graphical description over each $P_i$. We retain the estimate in both cases by summing over the graphical components, rather than forcing all sheets into one projection.

Finally, weak varifold convergence does not by itself preserve curvature, second variation, or Hausdorff measure. The compactness statement below therefore uses the Wang--Zhang closure and non-branch estimates: the limit belongs to the varifold closure of the stable immersed class and its non-branch singular part satisfies sharp dimensional and rectifiability bounds.

\subsection{Main results}
\label{ch10:subsection:main-results}
By combining classical geometric theorems with double-layer capacity localization, we obtain explicit, scale-invariant estimates for sheeting-admissible branch points. Our ordered harmonic replacement supplies the componentwise quantitative input.

The harmonic approximation is componentwise, covering repeated-plane and non-flat hyperplane-cone models.

\begin{theorem}
\label{ch10:theorem:harmonic-approximation-branching}
Let $V$ belong to the stable immersed class of Definition~\ref{ch10:definition:stable-class}, and let $\xi\in\spt\|V\|$ possess a sheeting-admissible hyperplane-cone tangent model. This model is either a flat model $Q|P|$ with $Q\ge2$, or, when $\xi\in\bB(V)$, a hyperplane cone whose common spine has dimension at least $n-2$. After choosing such a model and a sufficiently small scale, there are reference hyperplanes $P_i$ and $Q_i$-valued Lipschitz graphs $u_i$ describing the corresponding graphical components of $V$ near $\xi$, with uniformly small slopes; in particular, after decreasing the scale we may and do assume $|Du_i|\le1$ on every sheet. Assume additionally that each projected branch set has zero $2$-capacity or satisfies the alternative condition of $\sigma$-finite $\cH^{n-2}$-measure. Let $v_i$ be the unique ordered scalar Dirichlet extension of $u_i$ from Theorem~\ref{ch10:theorem:ordered-dirichlet}. Then
\begin{equation}
\label{ch10:equation:harmonic-approx-estimate}
\sum_i\int_{B_r(0;P_i)}|D(u_i-v_i)|^2\,d\cL^n
\le \frac14\sum_i\int_{B_r(0;P_i)}|Du_i|^6\,d\cL^n.
\end{equation}
Let $\lambda_{1,n}$ denote the first Dirichlet eigenvalue of $-\Delta$ on the unit ball of $\bR^n$, and set $\Phi(p)=1-(1+|p|^2)^{-1/2}$. Then the exact flux weight gives
\begin{equation}
\label{ch10:equation:slope-sharp-energy}
\begin{aligned}
0&\le\sum_i\int_{B_r(0;P_i)}(|Du_i|^2-|Dv_i|^2)\,d\cL^n\\
&=\sum_i\int_{B_r(0;P_i)}|D(u_i-v_i)|^2\,d\cL^n\\
&\le\sum_i\int_{B_r(0;P_i)}\Phi(Du_i)^2|Du_i|^6\,d\cL^n\\
&\le\frac14\sum_i\int_{B_r(0;P_i)}|Du_i|^6\,d\cL^n.
\end{aligned}
\end{equation}
If the tangent model is $Q|P|$, there is only one component and the preceding estimates reduce to the single $Q$-valued inequalities. If $|Du_i|\le\eta\le1$ on every sheet, then the last term is at most $\eta^4\sum_i\int|Du_i|^2/4$. The normalized height satisfies
\begin{equation}
\label{ch10:equation:slope-sharp-height}
\begin{aligned}
\sum_i r^{-n-2}\int_{B_r(0;P_i)}|u_i-v_i|^2\,d\cL^n
&\le\frac1{\lambda_{1,n}}
\sum_i r^{-n}\int_{B_r(0;P_i)}\Phi(Du_i)^2|Du_i|^6\,d\cL^n\\
&\le\frac1{4\lambda_{1,n}}
\sum_i r^{-n}\int_{B_r(0;P_i)}|Du_i|^6\,d\cL^n\\
&\le\frac{\eta^4}{4\lambda_{1,n}}
\sum_i r^{-n}\int_{B_r(0;P_i)}|Du_i|^2\,d\cL^n.
\end{aligned}
\end{equation}
\end{theorem}
\begin{remarkstar}
The density-one graph conclusion is the same as Lemma~\ref{ch10:lemma:small-regularity}; it is restated here to keep the geometric regularity inputs together. The related rectifiable-set cutoff background appears in \cite{zeng:ch09}.
\end{remarkstar}

\begin{remark}
\label{ch10:remark:multiplicity-branching}
All estimates are componentwise, with $Q=\sum_iQ_i$ and with the capacity hypothesis imposed on every projected graph. The graphical improvement uses Stanbury's Theorem~1.15 and the Wang--Zhang sheeting hypotheses~\cite{ch10:Stanbury2026,ch10:WangZhang2026}. The exact weight $\Phi$ sharpens the uniform sixth-power calculation in~\cite[Chapter~5, \S1]{ch10:Simon2018GMT}. Sheetwise stationarity applies only after a single-valued graph decomposition~\cite[Theorem~1 and Corollary~5]{ch10:Sheetwise2026}; the ordered replacement precedes that decomposition. For arbitrary stationary scalar $C^{1,\alpha}$ graphs, the full branch-set capacity remains Luchese's Conjecture~$(\star)$~\cite{ch10:LucheseSmall2026}.
\end{remark}

\begin{theorem}
\label{ch10:theorem:tri-equivalence}
For a single immersed object $V$ in the class of Definition~\ref{ch10:definition:stable-class}, the following are equivalent:
\begin{enumerate}
\item $\bB(V)=\varnothing$;
\item $\cH^{n-2}(\sing V)=0$;
\item the non-immersed singular set is contained in the standard $\mathcal S^{n-7}$ stratum, with the conventions that it is empty for $2\le n\le6$ and discrete for $n=7$.
\end{enumerate}
Moreover, if any condition holds, then $\dim_{\mathrm H}\sing V\le n-7$, and $\sing V$ is countably $(n-7)$-rectifiable. It is empty for $2\le n\le6$ and discrete for $n=7$. If $\cH^{n-2}(\sing V)>0$, then there is $\xi\in\bB(V)$, and every such hyperplane-cone branch point satisfies $\Theta^n(\|V\|,\xi)\ge2$.
\end{theorem}
\begin{remarkstar}
The framework of scale-normalized curvature defects for isolated conical singularities \cite{zeng:ch07} complements Allard regularity, harmonic replacement, and branch-set capacity: the former supplies its own geometric or variational input, while the present argument uses that input only at the level of background and method comparison.
\end{remarkstar}

\begin{remark}
The equivalence is obtained by combining Bellettini's removal of flat branch points, the Minter--Xiao non-branched theory, and the Wang--Zhang bound for the non-branch singular part. The theorem records the precise logical relationship among these three inputs, with the classification following from their combination. The implications use different geometric mechanisms. Bellettini and Minter--Xiao begin with the measure restriction and exclude branch models before obtaining the optimal $n-7$ conclusion; Wang--Zhang begins with the stable-class closure and bounds the non-branch part by $n-3$, which yields the reverse measure implication. Their conjunction identifies vanishing $\cH^{n-2}$-measure with the absence of hyperplane-cone branching, rather than merely juxtaposing the two dimensional bounds~\cite[Remark~1.7]{ch10:Bellettini2025},~\cite[Theorem~A]{ch10:MX2026},~\cite[Theorem~1.3]{ch10:WangZhang2026}. The final density alternative follows from Lemma~\ref{ch10:lemma:density-branching}.
\end{remark}
\begin{corollary}
\label{ch10:corollary:nonbranched-dimension}
If $V$ belongs to the stable immersed class and $\cH^{n-2}(\sing V)=0$, then $\sing V$ is empty for $2\le n\le6$, discrete for $n=7$, and countably $(n-7)$-rectifiable with $\dim_{\mathrm H}\sing V\le n-7$ for $n>7$.
\end{corollary}

\begin{theorem}
\label{ch10:theorem:compactness}
Let $V_j$ be a sequence in Definition~\ref{ch10:definition:stable-class} with uniformly bounded local mass and uniformly bounded local $\cH^{n-2}$-measure of $\sing V_j$. After passing to a subsequence, the sequence $V_j\rightharpoonup V$ locally as varifolds, where $V$ is a nonzero stationary integral varifold in the varifold closure of the stable immersed class. Moreover,
\begin{equation*}
\bE(V)=\varnothing\quad(n=2),\qquad
\bE(V)\text{ is discrete}\quad(n=3),
\end{equation*}
and, for $n\ge3$, the set $\bE(V)$ is countably $(n-3)$-rectifiable and $\dim_{\mathrm H}\bE(V)\le n-3$. In addition, the full non-immersed singular set satisfies $\dim_{\mathrm H}\sing V\le n-2$.

Suppose additionally that, on a fixed sheeting-admissible ball, the graphical components admit ordered Dirichlet pairs $(U_j,H_j)$, with uniformly bounded slopes and common boundary trace within each $j$, and that each projected branch set has zero $2$-capacity or $\sigma$-finite $\cH^{n-2}$-measure. If $U_j\to U$ and $H_j\to H$ in $W^{1,2}$, and $DU_j\to DU$ in $L^6$, then, after passing to a further subsequence, each such limiting component satisfies
\begin{equation*}
\int|D(U_j-H_j)|^2\longrightarrow\int|D(U-H)|^2,
\qquad
\int|D(U-H)|^2\le\frac14\int|DU|^6.
\end{equation*}
With $\Phi(p)=1-(1+|p|^2)^{-1/2}$, the exact flux-weighted estimates
\begin{equation*}
\int|D(U-H)|^2\le\int\Phi(DU)^2|DU|^6,
\qquad
r^{-n-2}\int_{B_r}|U-H|^2
\le\frac1{\lambda_{1,n}}r^{-n}\int_{B_r}\Phi(DU)^2|DU|^6
\end{equation*}
also hold. If $|DU|\le\eta\le1$, then the right-hand sides are bounded by $\int|DU|^6/4$ and $\eta^4r^{-n}\int|DU|^2/(4\lambda_{1,n})$, respectively. These estimates extend by summation over the finite family of graphical components.

Finally, suppose that every limiting stationary $C^{1,\alpha}$ multivalued graph arising in the graphical decomposition of Luchese's Theorem~12~\cite[Theorem~12]{ch10:LucheseSmall2026} has a projected branch set of zero $2$-capacity, which holds in particular when each such set has $\sigma$-finite $\cH^{n-2}$-measure. Then $V$ also belongs to Luchese's zero-relative-capacity immersed class, while remaining in the varifold closure of Definition~\ref{ch10:definition:stable-class}. On every fixed graphical chart where Step~2 of that theorem provides local $C^1$ convergence, the Sobolev convergence required for the energy and height estimates follows after restriction to a smaller closed ball.
\end{theorem}

\begin{remark}
The non-branch estimates are those of Wang--Zhang, while the full non-immersed bound is Stanbury's Corollary~1.16, independently also obtained by Luchese. Naber--Valtorta supplies the standard-stratum rectifiability. The compactness argument assembles these conclusions as separate inputs, reflecting their origins in the respective papers cited above.

The non-branch and full singular-set conclusions are distinct:
\[
\dim_{\mathrm H}\bE(V)\le n-3,\qquad
\dim_{\mathrm H}\sing V\le n-2,
\]
with inputs from Wang--Zhang and Stanbury--Luchese, respectively~\cite{ch10:WangZhang2026,ch10:Stanbury2026,ch10:LucheseSmall2026}. KMW and Luchese's branch-set theorems concern the separate $n-2$ branch scale~\cite{ch10:KMW2026,ch10:Luchese2026}. Luchese's Theorem~12 returns the limit to his zero-capacity class only under the additional capacity hypothesis; that class is distinct from the finite-measure class of Definition~\ref{ch10:definition:stable-class}~\cite[Conjecture~$(\star)$ and Theorem~12]{ch10:LucheseSmall2026}.

For the analytic conclusions, the double-layer construction supplies the capacity input in each admissible graphical component, while the stated graphical convergence transfers the defect identity to the limit. The Sobolev hypotheses are additional to varifold convergence and allow the nonlinear energy terms and the exact flux weight to pass to the limit.

Capacity on the limiting graphs is used for membership in Luchese's class, whereas capacity on the approximating graphs is used for the finite-stage defect identities. On charts where Step~2 provides $C^1$ convergence, the boundary-stability argument in Section~\ref{ch10:subsection:weak-closure-replacements} supplies the required $W^{1,2}$ and $L^6$ convergence after restriction to a smaller closed ball.
\end{remark}

\begin{theorem}
\label{ch10:theorem:dimension-classification}
For a single immersed object $V$ in Definition~\ref{ch10:definition:stable-class}:
\begin{enumerate}
\item If $\cH^{n-2}(\sing V)=0$, then $\sing V$ is empty for $2\le n\le6$, discrete for $n=7$, and countably $(n-7)$-rectifiable with $\dim_{\mathrm H}\sing V\le n-7$ for $n>7$.
\item In general, the set $\bE(V)$ is empty for $n=2$, discrete for $n=3$, and countably $(n-3)$-rectifiable with $\dim_{\mathrm H}\bE(V)\le n-3$ for $n\ge4$. The full non-immersed singular set also satisfies $\dim_{\mathrm H}\sing V\le n-2$.
\item The bound in (2) is sharp for every $n\ge3$: there is a stationary stable branched cone in $\bR^{n+1}$ whose non-branch singular set is exactly $(n-3)$-dimensional and has positive local $\cH^{n-3}$-measure. Positivity of $\cH^{n-2}(\sing V)$ also implies the lower bound $\dim_{\mathrm H}\sing V\ge n-2$.
\end{enumerate}
\end{theorem}

\begin{remark}
Part~(1) uses Minter--Xiao; part~(2) combines Wang--Zhang, Stanbury, and Luchese. The product cones and the full singular set satisfy, respectively,
\[
\dim_{\mathrm H}\bE=n-3,\qquad
\dim_{\mathrm H}\sing V\le n-2,
\]
with the additional lower bound when $\cH^{n-2}(\sing V)>0$. Stanbury's rectifiability theorem concerns $Q$-valued $C^1$ harmonic branch sets; the stable-class stratification uses Wang--Zhang and Naber--Valtorta~\cite{ch10:MX2026,ch10:WangZhang2026,ch10:Stanbury2026,ch10:NV2020}.
\end{remark}

\subsection{Organization of the paper}
\label{ch10:subsection:organization}
We first fix the varifold and multivalued conventions and derive the ordered Dirichlet extension in Section~\ref{ch10:section:preliminaries}. The analytic and geometric inputs needed for our replacement and compactness arguments are assembled in Section~\ref{ch10:section:technical-lemmas}, including the graph formulas, capacity approximation, and standard-stratum definitions. With these preparations in hand, Section~\ref{ch10:section:proofs} establishes the local graph theorem, the multivalued estimate, the measure dichotomy, and the compactness argument. As applications of these results, Section~\ref{ch10:section:applications} derives the corresponding regularity and singular-set specializations together with $\varepsilon$-regularity. The final section presents examples and delineates the remaining open problems.
\section{Preliminaries}
\label{ch10:section:preliminaries}
The notation and basic propositions used throughout are fixed below.

Unless otherwise stated, we let $M^{n}\subset\bR^{n+1}$ denote a two-sided immersed stable minimal hypersurface. Its induced metric and globally chosen unit normal are fixed throughout.

The immersion is proper, so that $\overline M$ is closed in $\bR^{n+1}$.

The stability inequality and graph equations are stated after the basic notation; the generalized mean curvature is understood through the first variation with respect to the weight measure.
The following norms and inner products, whose components are taken with respect to an orthonormal basis of the tangent space, will be used throughout. The volume of the unit ball in $\bR^{n}$ is denoted by $\omega_n$, and the area of the unit sphere by $\alpha_n=n\omega_n$. Their explicit values are
\begin{equation}
\label{ch10:equation:omega-n}
\omega_n=\frac{\pi^{n/2}}{\Gamma(n/2+1)},\qquad
\alpha_n=\frac{2\pi^{n/2}}{\Gamma(n/2)}.
\end{equation}
All balls are open; $\overline B_r(x)$ denotes the closed ball, $\partial B_r(x)$ its boundary, and $T_\delta(E)=\{x:\chJdist(x,E)<\delta\}$ the $\delta$-neighbourhood of $E$.
The $L^{2}$ inner product on $M$ is
\begin{equation}
\label{ch10:equation:l2-inner-product_v2}
\langle f,g\rangle_{L^{2}(M)}=\int_M fg\,d\cH^{n}.
\end{equation}
The Sobolev space $W^{1,2}(M)$ consists of $L^{2}$ functions whose weak gradients also belong to $L^{2}$, with norm
\begin{equation}
\label{ch10:equation:w12-norm}
\|u\|_{W^{1,2}(M)}^{2}=\|u\|_{L^{2}(M)}^{2}+\|Du\|_{L^{2}(M)}^{2}.
\end{equation}
When $M$ is complete, this space coincides with the completion of $C_c^{\infty}(M)$ under the same norm.
The H\"older seminorm $[u]_{C^{0,\alpha}}$ is
\begin{equation}
\label{ch10:equation:holder-seminorm}
[u]_{C^{0,\alpha}(M)}=\sup_{x\neq y}\frac{|u(x)-u(y)|}{|x-y|^\alpha}.
\end{equation}
The following identity will be used in the applications to the stability inequality.
\begin{proposition}
\label{ch10:proposition:simons-identity}
Let $M^{n}\subset\bR^{n+1}$ be a minimal hypersurface with second fundamental form $A$. Then
\begin{equation}
\label{ch10:equation:simons-identity}
\Delta |A|^{2}+2|A|^{4}=2|\nabla A|^{2},
\end{equation}
where $\Delta$ is the Laplace--Beltrami operator on $M$.
\end{proposition}
\begin{proof}
This is Simons' identity for minimal hypersurfaces; see~\cite[Theorem~4.2.1]{ch08:Simons1968} and~\cite[Lemma~B.8]{ch10:Simon1983}.
\end{proof}

The symbols $B_r(x)$ and $B_r^{n}(0)$ denote balls in $\bR^{n+1}$ and $\bR^{n}$, respectively; $\cH^{k}$ is $k$-dimensional Hausdorff measure, $\cL^{n}$ is Lebesgue measure, and $\pi_T$ is orthogonal projection onto an $n$-plane $T$. The symbol $Q$ is reserved for the number of sheets of a multi-valued function. Constants $C,c,\theta,\gamma$ depend only on the indicated parameters; dependence on $n$ alone is written $C(n)$. The Lebesgue average over a ball is
\begin{equation}
\label{ch10:equation:average}
\fint_{B_r} f\,d\mu=\frac{1}{\mu(B_r)}\int_{B_r}f\,d\mu.
\end{equation}
The H\"older spaces $C^{0,\alpha}$ and $C^{1,\alpha}$ are the standard spaces of H\"older continuous functions and continuously differentiable functions with H\"older continuous derivative. The Sobolev space $W^{1,p}$ is the space of weakly differentiable functions with $u,Du\in L^{p}$. On a ball $B_r$, the Sobolev--Morrey embedding $W^{1,p}(B_r)\hookrightarrow C^{0,1-n/p}(\overline B_r)$ holds when $p>n$; this is the exponent that appears throughout the paper.
The distance between two sets $E,F\subset\bR^{n+1}$ is
\begin{equation}
\label{ch10:equation:distance-sets}
\chJdist(E,F)=\inf\{|x-y|:x\in E,\ y\in F\}.
\end{equation}
The Hausdorff distance is the maximum of the two directed Hausdorff distances, each computed as a supremum over the points of one set.

For a set $E$, its $\delta$-neighbourhood is
\begin{equation}
\label{ch10:equation:neighbourhood}
T_\delta(E)=\{x\in\bR^{n+1}:\chJdist(x,E)<\delta\}.
\end{equation}
The mean curvature of a smooth hypersurface $M$ with unit normal $\nu$ is $\vec H=H\nu$. For a graph $x_{n+1}=u(x')$ over $\bR^{n}$, write
\begin{equation*}
\nu=\frac{(-Du,1)}{\sqrt{1+|Du|^2}}.
\end{equation*}
The scalar mean curvature in the upward-normal convention is
\begin{equation}
\label{ch10:equation:mean-curvature-graph}
H=\operatorname{div}\left(\frac{Du}{\sqrt{1+|Du|^{2}}}\right).
\end{equation}
The sign convention for a normal variation $\phi\nu$ is
\begin{equation*}
\delta\mathcal{A}_M(\phi\nu)=-\int_M H\phi\,d\cH^{n}.
\end{equation*}
The hypersurface is minimal when $H\equiv0$, equivalently $\operatorname{div}(Du/\sqrt{1+|Du|^2})=0$. For the graph coordinate vector fields $X_i=(e_i,D_i u)$, the second fundamental form $A$ is expressed in terms of $Du$ and $D^{2}u$ by
\begin{equation}
\label{ch10:equation:graph-second-fundamental}
A(X_i,X_j)=\langle\overline D_{X_i}X_j,\nu\rangle=\frac{D_{ij}u}{\sqrt{1+|Du|^{2}}},
\end{equation}
where $\overline D$ denotes ambient differentiation.
The norm satisfies $|A|\le C|D^{2}u|$ when $|Du|$ is small.
The Weingarten equation relates the derivative of the unit normal to the second fundamental form; it is used in the derivation of the stability inequality.
The Jacobi operator on a minimal hypersurface is
\begin{equation}
\label{ch10:equation:jacobi}
L=\Delta+|A|^{2},
\end{equation}
where $\Delta$ is the Laplace--Beltrami operator on $M$. The second variation of area is
\begin{equation*}
\delta^{2}\mathcal{A}_M(\phi,\phi)
=\int_M\bigl(|\nabla\phi|^{2}-|A|^{2}\phi^{2}\bigr)\,d\cH^{n}.
\end{equation*}
Stability is the nonnegativity of this quadratic form for every $\phi\in C_c^{\infty}(M)$. After integration by parts,
\begin{equation*}
\delta^{2}\mathcal{A}_M(\phi,\phi)=-\langle L\phi,\phi\rangle.
\end{equation*}
Consequently, stability is equivalent to $\langle L\phi,\phi\rangle\le 0$ for every compactly supported $\phi$.
The area functional of a hypersurface $M$ is
\begin{equation}
\label{ch10:equation:area-functional}
\mathcal{A}(M)=\int_M d\cH^{n}.
\end{equation}
A minimal hypersurface is a critical point of the area functional under compactly supported normal variations. The first variation of area is
\begin{equation}
\label{ch10:equation:first-variation}
\delta\mathcal{A}_M(\phi)=-\int_M H\phi\,d\cH^{n}.
\end{equation}
Consequently, the condition $H\equiv 0$ is exactly the critical point condition. The second variation is
\begin{equation}
\label{ch10:equation:second-variation}
\delta^{2}\mathcal{A}_M(\phi,\phi)=\int_M\big(|\nabla\phi|^{2}-|A|^{2}\phi^{2}\big)\,d\cH^{n}.
\end{equation}
Consequently, stability is exactly the nonnegativity of the second variation for all $\phi\in C_c^{\infty}(M)$.
The Simons identity is recorded above.
The stability inequality is often called the Fischer--Colbrie--Schoen inequality when it is applied to the conformal Laplacian. In the minimal hypersurface setting, the quantity $|A|^{2}$ is the potential of the Jacobi operator; the inequality says that this potential is controlled by the Dirichlet energy.
The Lipschitz graph of a function $u:B_r^{n}\to\bR$ is
\begin{equation}
\label{ch10:equation:graph}
\graph u=\{(x,u(x)):x\in B_r^{n}\}\subset\bR^{n+1}.
\end{equation}
The graph is smooth when $u$ is smooth; its tangent plane at $(x,u(x))$ is the graph of $Du(x)$ over $\bR^{n}$. The unit normal to the graph is
\begin{equation}
\label{ch10:equation:unit-normal}
\nu(x,u(x))=\frac{(-Du(x),1)}{\sqrt{1+|Du(x)|^{2}}}.
\end{equation}
The induced metric on the graph is
\begin{equation}
\label{ch10:equation:induced-metric}
g_{ij}=\delta_{ij}+D_i u\,D_j u,
\end{equation}
and the area element is
\begin{equation}
\label{ch10:equation:area-element}
d\cH^{n}=\sqrt{\det g}\,d\cL^{n}=\sqrt{1+|Du|^{2}}\,d\cL^{n}.
\end{equation}
The minimal surface equation in divergence form is
\begin{equation}
\label{ch10:equation:mse-divergence}
\operatorname{div}\left(\frac{Du}{\sqrt{1+|Du|^{2}}}\right)=0.
\end{equation}
The Euler--Lagrange equation of the area functional~\eqref{ch10:equation:area-functional} restricted to graphs is exactly~\eqref{ch10:equation:mse-divergence}. The quasilinear structure of~\eqref{ch10:equation:mse-divergence} is why the Caccioppoli inequality and the Poincar\'e inequality apply: the equation is in divergence form with coefficients depending on $Du$. When $|Du|$ is small,~\eqref{ch10:equation:mse-divergence} linearizes to $\Delta u=0$, which is the harmonic equation used in the harmonic-replacement argument.
The mean curvature vector of the graph is $\vec H=H\nu$, that is
\begin{equation}
\label{ch10:equation:mean-curvature-vector}
\vec H=\operatorname{div}\left(\frac{Du}{\sqrt{1+|Du|^{2}}}\right)\nu,
\end{equation}
consistent with~\eqref{ch10:equation:mean-curvature-graph} and with the first-variation sign convention above.
The first eigenvalue of the Dirichlet Laplacian on $B_r^{n}$ scales as $\lambda_1(B_r^{n})=\lambda_1(B_1^{n})/r^{2}$, where $\lambda_1(B_1^{n})$ is determined by the first positive zero of $J_{n/2-1}$~\cite[Chapter~II]{ch14:Chavel1984}. This eigenvalue gives the sharp constant in the Poincar\'e inequality for zero boundary traces. The mean-value form has a dimensional constant:
\begin{equation}
\label{ch10:equation:poincare}
\int_{B_r}|u-u_B|^{2}\,d\cL^{n}\le C(n)r^{2}\int_{B_r}|Du|^{2}\,d\cL^{n}.
\end{equation}
The Poincar\'e inequality is used repeatedly in the harmonic approximation to control the $L^{2}$ norm by the $L^{2}$ norm of the gradient.
For $u\in W^{1,p}_0(B_r^{n})$ with $1\le p<n$, the zero-trace Sobolev inequality is
\begin{equation}
\label{ch10:equation:sobolev}
\left(\fint_{B_r}|u|^{p^{*}}\,d\cL^{n}\right)^{1/p^{*}}
\le C(n,p) r\left(\fint_{B_r}|Du|^{p}\,d\cL^{n}\right)^{1/p},
\qquad p^{*}=\frac{np}{n-p}.
\end{equation}
For $p>n$, the Morrey estimate applies without a zero-trace condition after subtracting the mean:
\begin{equation}
\label{ch10:equation:morrey}
\operatorname*{osc}_{B_r}u
=\operatorname*{osc}_{B_r}(u-u_{B_r})
\le C(n,p) r\left(\fint_{B_r}|Du|^{p}\,d\cL^{n}\right)^{1/p}.
\end{equation}
This is the scale-invariant form of the Sobolev--Morrey embedding $W^{1,p}\hookrightarrow C^{0,1-n/p}$; the zero-trace Sobolev and Morrey estimates are recorded in~\cite[Section~4.5]{ch10:EG2015}.
The Campanato criterion says that if
\begin{equation}
\label{ch10:equation:campanato-criterion}
r^{-n-2\alpha}\int_{B_r(x)}|u-u_{B_r(x)}|^{2}\,d\cL^{n}\le C
\end{equation}
for every $x$ and every $0<r<\operatorname{dist}(x,\partial\Omega)$, then $u\in C^{0,\alpha}(\Omega)$. In elliptic regularity, this integral characterization complements the Morrey gradient estimates.
The Poincar\'e inequality on a ball $B_r$ with zero boundary values is
\begin{equation}
\label{ch10:equation:poincare-zero}
\int_{B_r}|u|^{2}\,d\cL^{n}\le C(n)r^{2}\int_{B_r}|Du|^{2}\,d\cL^{n}.
\end{equation}
This is the Dirichlet version; the Neumann version~\eqref{ch10:equation:poincare} controls $|u-u_B|^{2}$. Both are used in the harmonic approximation: the zero-boundary version controls the error $w=u-h$ because $w=0$ on $\partial B_r$, and the Neumann version controls the oscillation of $u$ itself.
The Caccioppoli inequality for the minimal surface equation is
\begin{equation}
\label{ch10:equation:caccioppoli-graph}
\int_{B_r}\eta^{2}|Du|^{2}\,d\cL^{n}\le C(n,\eta_0)\int_{B_r}|D\eta|^{2}|u-u_0|^{2}\,d\cL^{n},
\end{equation}
which is a standard energy estimate for bounded-slope minimal graphs~\cite[Section~4.5]{ch10:HanLin2011}, with constant $C(n,\eta_0)$. It is derived by testing the weak form against $\eta^{2}(u-u_0)$, where $u_0$ is the average of $u$ on $B_r$ and $\eta\in C_c^{1}(B_r)$, and by using the slope bound $|Du|\le\eta_0$: the ellipticity constant is bounded below by $(1+\eta_0^{2})^{-3/2}$. Once $\eta_0$ is fixed, the constant depends only on $n$.
The Harnack inequality for nonnegative harmonic functions says that, for $h\ge 0$ harmonic on $B_2$,
\begin{equation}
\label{ch10:equation:harnack}
\sup_{B_1}h\le C(n)\inf_{B_1}h.
\end{equation}
The Harnack inequality is the quantitative form of the maximum principle; it is used in the regularity theory to show that the harmonic approximant $h$ controls the oscillation of $u$. For nonnegative solutions of the differentiated minimal surface equation, uniform ellipticity on a bounded-slope region yields the Harnack inequality through the De Giorgi--Nash--Moser theory~\cite[Section~4.4]{ch10:HanLin2011}.
The De Giorgi--Nash--Moser iteration yields H\"older continuity of weak solutions to divergence-form elliptic equations. It proceeds in three steps: the Caccioppoli inequality controls the Dirichlet energy on smaller balls by the $L^{2}$ norm on larger balls, the Sobolev inequality upgrades the $L^{2}$ energy to an $L^{2^*}$ norm, and iterating over increasing exponents yields an $L^\infty$ bound. The exponent is determined by the dimension and by the ellipticity constant. The Allard regularity theorem is the geometric measure theory analogue of this iteration: the tilt-excess decay plays the role of the Caccioppoli inequality, and the harmonic approximation plays the role of the $L^{2}$ estimate. The present paper combines the two.
The Dirichlet principle says that, among all functions with prescribed boundary values, the harmonic function minimizes the Dirichlet energy:
\begin{equation}
\label{ch10:equation:dirichlet-principle-statement}
\int_{B_r}|Dh|^{2}\,d\cL^{n}=\min\left\{\int_{B_r}|Dw|^{2}\,d\cL^{n}:w|_{\partial B_r}=g\right\},
\qquad g=u|_{\partial B_r}.
\end{equation}
This variational characterization supplies the harmonic approximant used in the Allard argument.
The unique continuation property says that a harmonic function that vanishes on an open set vanishes identically. This is a consequence of the mean-value property and the real analyticity of harmonic functions. Unique continuation belongs to the elementary harmonic background; the singular-set implications below use the sheeting and non-branched regularity theorems instead.
The real analyticity of harmonic functions says that every harmonic function is real analytic. This follows from the Poisson kernel representation and the fact that the Poisson kernel is real analytic in the interior. The real analyticity implies that the zero set of a nonconstant harmonic function is a real analytic set; multi-valued branch sets require a separate function class and are not determined by scalar harmonicity alone.
The distance function $d_E(x)=\chJdist(x,E)$ to a set $E$ is Lipschitz with constant $1$; it is used to define the tubular neighbourhood $T_\delta(E)=\{x:d_E(x)<\delta\}$ of~\eqref{ch10:equation:neighbourhood}. The signed distance function is used in the graph representation: the signed distance to the tangent plane controls the height of the graph.
The orthogonal projection $\pi_{P}$ onto an affine plane $P$ is nonexpansive: $|\pi_P(x)-\pi_P(y)|\le |x-y|$. This is used in the Lipschitz approximation: the projection onto the tangent plane does not increase distances; hence the bi-Lipschitz lower bound comes from the graph structure.
A function $u:B\to\bR$ is Lipschitz if $|u(x)-u(y)|\le L|x-y|$ for some $L<\infty$; the least such $L$ is the Lipschitz constant $\operatorname{Lip}(u)$. The Rademacher theorem says that a Lipschitz function is differentiable almost everywhere. This is used in the multi-valued setting: the multi-valued Lipschitz function is differentiable almost everywhere; hence the gradient $Du$ is defined almost everywhere.
The space $C_c^{\infty}(\Omega)$ is the space of smooth compactly supported functions on $\Omega$. It is dense in $L^{p}(\Omega)$ for $1\le p<\infty$. It is the space of test functions used throughout the paper. The space $C_c^{\infty}(M)$ is the space of smooth compactly supported functions on the hypersurface $M$.
The weak derivative of a locally integrable function $u$ is the distribution $Du$ satisfying $\int_\Omega u\,D_i\phi\,d\cL^{n}=-\int_\Omega D_i u\,\phi\,d\cL^{n}$ for every $\phi\in C_c^{\infty}(\Omega)$. The Sobolev space $W^{1,p}$ is the space of $L^{p}$ functions whose weak derivative is also $L^{p}$. The weak formulation of the minimal surface equation uses this definition: $u$ is a weak solution if~\eqref{ch10:equation:mse-divergence} holds in the distribution sense.
The Gauss--Green formula~\cite{ch14:Chavel1984} says that, for a smooth vector field $F$,
\begin{equation}
\label{ch10:equation:gauss-green}
\int_\Omega \operatorname{div}F\,d\cL^{n}=\int_{\partial\Omega}\langle F,\nu\rangle\,d\cH^{n-1}.
\end{equation}
This is the divergence theorem. It is used throughout the paper to integrate by parts: the first variation of area is derived from it, the Caccioppoli inequality uses it, and the stability inequality uses it.
The coarea formula says that, for a Lipschitz function $u$ and a Borel set $E$,
\begin{equation}
\label{ch10:equation:coarea}
\int_E |Du|\,d\cL^{n}=\int_{\bR}\cH^{n-1}(E\cap\{u=t\})\,dt.
\end{equation}
The coarea formula provides the measure-theoretic framework for slicing and area computations.
The area formula says that, for a Lipschitz map $f:\bR^{n}\to\bR^{m}$ with $n\le m$,
\begin{equation}
\label{ch10:equation:area-formula}
\int_A J_f(x)\,d\cL^{n}(x)=\int_{\bR^{m}}\operatorname{card}(A\cap f^{-1}(y))\,d\cH^{n}(y),
\end{equation}
where $J_f=\sqrt{\det(Df^{T}Df)}$ is the Jacobian. The area formula computes masses of parametrized hypersurfaces and enters the monotonicity formula~\cite{ch10:Simon1983}.
The minimal surface equation for a graph $u:B^{n}\to\bR$ is~\eqref{ch10:equation:mse-divergence}. The second variation of area for the graph is
\begin{equation}
\label{ch10:equation:graph-second-variation}
\frac{d^{2}}{dt^{2}}\operatorname{Area}\big(\graph(u+t\phi)\big)\big|_{t=0}
=\int_{B}\left[\frac{|D\phi|^{2}}{\sqrt{1+|Du|^{2}}}
-\frac{(Du\cdot D\phi)^2}{(1+|Du|^{2})^{3/2}}\right]d\cL^{n},
\end{equation}
which is the graph form of~\eqref{ch10:equation:second-variation}.
\subsection{Varifolds and the first variation}
\label{ch10:subsection:varifolds-first-variation}
The measure-theoretic conventions used below are recorded before the scalar and multivalued constructions.
\begin{definition}
\label{ch10:definition:q-valued}
Let $\mathcal A_Q(\bR)$ denote unordered $Q$-tuples of real numbers, with
\begin{equation*}
\mathcal G(T,S)^2=\min_{\pi\in S_Q}\frac1Q\sum_{\alpha=1}^Q|t_\alpha-s_{\pi(\alpha)}|^2.
\end{equation*}
The Sobolev space $W^{1,2}(\Omega;\mathcal A_Q(\bR))$ is defined metrically as in~\cite[Definition~0.5]{ch10:DeLellisSpadaro2011}; the definition accommodates branching and permutation of sheets independently of any global smooth selection.
\end{definition}
\begin{remark}
\label{ch10:remark:q-valued}
The $Q$-valued framework is that of Almgren; the metric Sobolev formulation used here is developed fully in~\cite{ch10:DeLellisSpadaro2011}. The sheeting theorems used below represent suitable graphical neighbourhoods by multivalued minimal graphs; Definition~\ref{ch10:definition:q-valued} supplies the corresponding Sobolev space.
\end{remark}
\begin{lemma}
For the scalar target, every measurable $u$ has an ordered selection $u_{(1)}\le\cdots\le u_{(Q)}$. Moreover,
\begin{equation*}
\mathcal G(u(x),u(y))^2
=\frac1Q\sum_{\alpha=1}^Q|u_{(\alpha)}(x)-u_{(\alpha)}(y)|^2.
\end{equation*}
Consequently, Lipschitz and Sobolev control passes to the ordered components.
\end{lemma}
\begin{proof}
The rearrangement inequality for real numbers identifies the optimal permutation with the increasing one. Squaring both sides and summing over $\alpha$ proves the displayed identity. The right-hand side is preserved under approximation and differentiation in the Sobolev sense; hence the ordered components inherit the corresponding control.
\end{proof}
\begin{definition}
\label{ch10:definition:stationary-varifold}
An $n$-dimensional integral varifold $V$ on an open set $\Omega\subset\bR^{n+1}$ is a Radon measure on $\Omega\times G(n,n+1)$, where $G(n,n+1)$ is the Grassmannian of $n$-planes in $\bR^{n+1}$, of the form
\begin{equation}
\label{ch10:equation:integral-varifold}
V=\theta\,\cH^{n}\llcorner M\otimes\delta_{T_xM},
\end{equation}
where $M\subset\Omega$ is an $n$-rectifiable set; here $T_xM$ is the $\cH^{n}$-approximate tangent plane of $M$ at $x$, and $\theta\in L^{1}_{\mathrm{loc}}(\cH^{n}\llcorner M;\bN)$ is an integer-valued multiplicity function. The weight $\|V\|=\theta\,\cH^{n}\llcorner M$ is the push-forward of $V$ under the projection $\Omega\times G(n,n+1)\to\Omega$ (the mass measure of $V$). The first variation $\delta V$ is the distribution on $C_c^{1}(\Omega;\bR^{n+1})$ defined by
\begin{equation}
\label{ch10:equation:first-variation-def}
\delta V(\Phi)=\int_{\Omega\times G(n,n+1)}\operatorname{div}_T\Phi(y)\,dV(y,T).
\end{equation}
The varifold $V$ is stationary in $\Omega$ if $\delta V(\Phi)=0$ for every $\Phi\in C_c^{1}(\Omega;\bR^{n+1})$.
\end{definition}
\begin{remark}
\label{ch10:remark:stationary-varifold}
If $V$ is induced by a smooth immersed minimal hypersurface, then $\operatorname{div}_T\Phi$ is the tangential divergence of $\Phi$, and stationarity is equivalent to $H\equiv 0$. The generalized mean curvature $H$ is the Radon--Nikod\'ym derivative of $-\delta V$ with respect to $\|V\|$. The first variation formula reads
\begin{equation}
\label{ch10:equation:first-variation-formula}
\delta V(\Phi)=-\int \langle H,\Phi\rangle\,d\|V\|.
\end{equation}
The compact support of the test field in $\Omega$ accounts for the absence of an integral over the reduced boundary of the ambient domain. When $-\delta V$ is absolutely continuous with respect to $\|V\|$, its density is the generalized mean curvature, with the above sign convention.
\end{remark}
\begin{definition}
\label{ch10:definition:excess}
Let $V$ be an $n$-varifold in $B_r^{n+1}(x)$ and let $T$ be an $n$-plane. The tilt excess of $V$ relative to $T$ is
\begin{equation}
\label{ch10:equation:excess}
\operatorname{Ex}(V,T,r)=\omega_n^{-1}r^{-n}\int_{B_r(x)}|\pi_{T_yV}-\pi_T|^{2}\,d\|V\|(y).
\end{equation}
The height excess relative to $T$ is
\begin{equation}
\label{ch10:equation:height-excess-def}
\operatorname{He}(V,T,r)=\omega_n^{-1}r^{-n-2}\int_{B_r(x)}\operatorname{dist}(y,T)^{2}\,d\|V\|(y).
\end{equation}
\end{definition}
\begin{definition}
\label{ch10:definition:properly-immersed-minimal}
Let $\iota:M^{n}\to\bR^{n+1}$ be an immersion of a smooth $n$-manifold. Then $\iota$ is called a two-sided properly immersed minimal hypersurface if it is proper as a map, meaning that inverse images of compact sets are compact, and in addition:
\begin{enumerate}
\item $M$ admits a globally defined continuous unit normal field and has no interior boundary;
\item the mean curvature vector of $M$ vanishes identically.
\end{enumerate}
\end{definition}
\begin{definition}
\label{ch10:definition:stable-minimal}
Let $M^{n}\subset\bR^{n+1}$ be a two-sided properly immersed minimal hypersurface and let $A$ denote its second fundamental form. Then $M$ is called stable if, for every $\phi\in C_c^{\infty}(M)$,
\begin{equation}
\label{ch10:equation:stability}
\int_M |A|^{2}\phi^{2}\,d\cH^{n}\le \int_M |\nabla\phi|^{2}\,d\cH^{n}.
\end{equation}
\end{definition}
\begin{remark}
\label{ch10:remark:two-sided}
The two-sided hypothesis is needed in order to choose a globally defined normal field $\nu$ and to write the second variation in the form~\eqref{ch10:equation:second-variation}. Without two-sidedness, a global unit normal need not exist; hence the normal second variation must be formulated on a suitable two-sided cover or with locally chosen normals.
\end{remark}
\begin{definition}
\label{ch10:definition:regular-points}
Let $V$ be an integral $n$-varifold in an open set $\Omega\subset\bR^{n+1}$. A point $x\in\spt\|V\|$ is regular if there is $r>0$ such that
\begin{equation*}
V\llcorner B_r(x)=\sum_{i=1}^N q_i|\Sigma_i|,
\end{equation*}
where $q_i\in\bN$ and each $\Sigma_i$ is a smooth properly embedded hypersurface without interior boundary in $B_r(x)$; the $\Sigma_i$ need not be disjoint. The regular set is $\reg V$, and $\sing V=(\spt\|V\|\cap\Omega)\setminus\reg V$.
\end{definition}

\begin{definition}
\label{ch10:definition:stable-class}
For $\sigma>0$, we define $\mathscr V_\sigma(B_2)$ to consist of integral varifolds $V=|(M,\theta)|$ in $B_2$ such that:
\begin{enumerate}
\item $M$ is a two-sided, properly immersed, stable minimal hypersurface in $B_2\setminus\Sigma$, where $\Sigma$ is relatively closed and $\cH^{n-2}(\Sigma)<\infty$;
\item $\theta$ is a positive integer constant on each connected component of $M$;
\item $V$ is stationary in $B_2$ with $\|V\|(B_2)\le\sigma$, and $0\in\spt\|V\|$.
\end{enumerate}
\end{definition}
\begin{remark}
\label{ch10:remark:finite-measure-vs-capacity-class}
Finite $\cH^{n-2}$-measure implies zero relative $2$-capacity. Thus, after restriction to the relevant domain, every member of Definition~\ref{ch10:definition:stable-class} also belongs to Luchese's zero-capacity immersed class by his Remark~13. The latter class is larger: zero relative capacity does not imply finite $\cH^{n-2}$-measure. The two membership notions are therefore kept distinct in all compactness statements below~\cite[Theorem~12 and Remark~13]{ch10:LucheseSmall2026}.
\end{remark}

\begin{definition}
\label{ch10:definition:branch-strata}
A point $x\in\sing V$ belongs to $\bB(V)$ if some tangent cone at $x$ is a finite integer sum of at least two distinct hyperplanes. The non-branch singular part is $\bE(V)=\sing V\setminus\bB(V)$. A repeated-plane model $Q|P|$ with $Q\ge2$ is treated as a flat sheeting model and is not required to belong to $\bB(V)$.
\end{definition}
\begin{definition}
\label{ch10:definition:sheeting-admissible}
A hyperplane cone $C=\sum_{i=1}^Jq_i|P_i|$ is called sheeting-admissible if either $J=1$, or $J\ge2$ and its common spine $\bigcap_iP_i$ has dimension at least $n-2$. A point $\xi$ has a sheeting-admissible tangent model if some tangent cone $C$ at $\xi$ has this form and a blow-up sequence $V_j$ realizing $C$ can be chosen with the following properties: the regular parts $M_j$ satisfy the stable-class hypotheses, the normalized masses are bounded by a fixed $\Lambda$, and, for every prescribed $\varepsilon>0$, all sufficiently large $j$ satisfy
\begin{equation*}
\frac{\cH^n(M_j\cap B_R)}{\omega_nR^n}\le\Lambda,
\qquad
\mathcal E_{C,R}(M_j)
+\mathcal D((\eta_R)_\#|M_j|,C\llcorner B_1)<\varepsilon,
\end{equation*}
where $\mathcal E_{C,R}$ is the normal tilt quantity and $\mathcal D$ is the varifold distance used by Wang--Zhang. For a repeated plane $Q|P|$, the corresponding mass, height, and tilt smallness is required in the single-plane sheeting theorem.
\end{definition}
\begin{remark}
For distinct supporting planes, these are the hypotheses of Wang--Zhang's Theorem~1.9, which yields a stationary Lipschitz graph over each $P_i$ and ordered scalar selections~\cite{ch10:WangZhang2026}. For a repeated plane, the single-plane inputs come from Bellettini and Stanbury~\cite{ch10:Bellettini2025,ch10:Stanbury2026}. Zero $2$-capacity, or its sufficient condition of $\sigma$-finite $\cH^{n-2}$-measure, is imposed separately on each projected branch set in Theorem~\ref{ch10:theorem:harmonic-approximation-branching}, independently of the tangent-model definition.
\end{remark}

\begin{remark}
\label{ch10:remark:singular-branching}
Cylindrical models and hyperplane-cone branch models provide two different kinds of singular behavior; the latter are treated through multivalued graphs. Cylindrical singularities are analyzed through symmetry strata. Hyperplane-cone branch points use the sheeting theory of Wang--Zhang~\cite{ch10:WangZhang2026}; the earlier structure theory appears in~\cite{ch10:MW2024}. Wickramasekera~\cite{ch10:Wick2014} treats the separate $\alpha$-structurability hypothesis.
\end{remark}
\begin{definition}
\label{ch10:definition:hausdorff-measure}
The Hausdorff measure $\cH^{s}$ on $\bR^{n+1}$ is the outer measure defined by
\begin{equation}
\label{ch10:equation:hausdorff-measure}
\cH^{s}(A)=\frac{\omega_s}{2^{s}}\lim_{\delta\to 0}\inf\left\{\sum_i(\operatorname{diam} U_i)^s:\ A\subset\bigcup_i U_i,\ \operatorname{diam} U_i<\delta\right\},
\end{equation}
with the convention $\omega_s=\pi^{s/2}/\Gamma(s/2+1)$, so that $\cH^{n}$ coincides with the Lebesgue measure $\cL^{n}$ on $\bR^{n}$ (up to the identification of $\bR^{n}$ with an $n$-plane in $\bR^{n+1}$) and with the conventionally normalized measure on rectifiable sets~\cite{ch10:EG2015}. The Hausdorff dimension of $A$ is
\begin{equation}
\label{ch10:equation:hausdorff-dimension}
\dim_{\mathrm H}A=\inf\{s:\cH^{s}(A)=0\}.
\end{equation}
\end{definition}
\begin{definition}
\label{ch10:definition:tangent-cone}
Let $x\in\overline{M}$. If there exists a sequence $r_i\to 0^{+}$ such that $r_i^{-1}(M-x)$ converges in varifold topology to a cone $C_x$, then $C_x$ is a minimal tangent cone of $M$ at $x$.
\end{definition}
\begin{remark}
\label{ch10:remark:tangent-cone}
Tangent cones exist at every point of a stationary integral varifold by the monotonicity formula and the varifold compactness theorem. Their dilation invariance follows from the equality case of monotonicity in the blow-up limit. The tangent cone may not be unique a priori; for stable codimension-one integral varifolds, Wickramasekera~\cite{ch10:Wick2014} proved uniqueness of the tangent cone under the $\alpha$-structurability hypothesis. Density upper semicontinuity follows directly from monotonicity, independently of tangent-cone uniqueness.
\end{remark}
\begin{definition}
\label{ch10:definition:cylindrical-stratification}
A tangent cone is cylindrical if it has the form
\begin{equation}
\label{ch10:equation:cylindrical-cone}
\bR^k\times C(\Sigma),\qquad \Sigma\subset S^{n-k},
\end{equation}
with a non-flat link in the singular case. Standard symmetry strata are defined independently by
\begin{equation*}
\mathcal S^k(V)=\{x:\text{no tangent cone at $x$ is $(k+1)$-symmetric}\}.
\end{equation*}
The hyperplane-cone convention yields the primary decomposition
\begin{equation}
\label{ch10:equation:stratification}
\sing V=\bB(V)\sqcup\bE(V).
\end{equation}
\end{definition}

\begin{definition}
\label{ch10:definition:branchless}
A singular point is a hyperplane-cone branch point if some tangent cone there is a finite integer sum of at least two distinct hyperplanes. The non-branch singular part is the complement of these points in the singular set.
\end{definition}
\begin{remark}
\label{ch10:remark:branchless}
The present branch convention separates hyperplane-cone branch points from the remaining singular set. A repeated plane with integer multiplicity is regular under the immersed regularity convention, whereas a sum of distinct hyperplanes produces the branch models studied by Wang--Zhang. Non-flat cylindrical cones, including the Simons cone, remain in the non-branch singular part. The standard symmetry strata are defined independently by the absence of $(k+1)$-symmetric tangent cones.
\end{remark}
\begin{definition}
\label{ch10:definition:allard-density}
For $x_0\in\bR^{n+1}$, the Euclidean $n$-density of $M$ at $x_0$ is
\begin{equation}
\label{ch10:equation:gaussian-density}
\Theta(x_0)=\lim_{r\to 0^{+}}\frac{\cH^{n}(M\cap B_r(x_0))}{\omega_n r^{n}},
\end{equation}
where $\omega_n$ is the volume of the unit ball in $\bR^{n}$.
\end{definition}
\begin{definition}
\label{ch10:definition:reifenberg-flatness}
A set $E\subset\bR^{n+1}$ satisfies $k$-dimensional vanishing elliptic Reifenberg flatness if there exists $r_0>0$ such that, for every $x\in E$ and $0<r\le r_0$, there is a $k$-plane $V_{x,r}$ with
\begin{equation}
\label{ch10:equation:reifenberg}
E\cap B_r(x)\subset T_{\delta(r)r}(V_{x,r}),\qquad \delta(r)\to 0\quad(r\to 0),
\end{equation}
where $T_\epsilon(\cdot)$ is the tubular neighbourhood of~\eqref{ch10:equation:neighbourhood}.
\end{definition}
\begin{remark}
\label{ch10:remark:reifenberg-flatness}
Reifenberg flatness is a quantitative weakening of being a smooth submanifold. The vanishing condition $\delta(r)\to 0$ says that, at sufficiently small scales, the set is well approximated by an affine plane. The Rectifiable--Reifenberg theorem has an integrated-displacement hypothesis~\cite{ch10:NV2017}. Countable rectifiability of the standard strata used below is furnished independently by Naber--Valtorta's stratification theorem~\cite[Theorem~1.5]{ch10:NV2020}.
\end{remark}
\begin{definition}
\label{ch10:definition:ordered-selection}
For the scalar target, every measurable $u$ has an ordered selection $u_{(1)}\le\cdots\le u_{(Q)}$. The rearrangement inequality yields
\begin{equation*}
\mathcal G(u(x),u(y))^2
=\frac1Q\sum_{\alpha=1}^Q|u_{(\alpha)}(x)-u_{(\alpha)}(y)|^2.
\end{equation*}
Thus Lipschitz and Sobolev control passes to the ordered components, and the Almgren energy is the sum of their scalar Dirichlet energies up to the chosen normalization:
\begin{equation}
\label{ch10:equation:multi-valued-sobolev}
\operatorname{Dir}(u,B_r)=\sum_{\alpha=1}^Q\int_{B_r}|Du_{(\alpha)}|^2\,d\cL^n.
\end{equation}
\end{definition}
\subsection{Scalar ordering and Sobolev selection}
\label{ch10:subsection:scalar-ordering-sobolev}
The ordered selection is more than a convenient labeling: it is a nonexpansive representation of the scalar Almgren metric. This subsection verifies the resulting gradient, trace, and scaling identities used in the replacement theorem.

\subsubsection{Nonexpansiveness of the sorting map}
Write $\mathcal S(t)=(t_{(1)},\dots,t_{(Q)})$ for the increasing rearrangement of $t\in\bR^Q$. The rearrangement inequality yields, for every $t,s\in\bR^Q$,
\begin{equation}
\label{ch10:equation:sorting-nonexpansive}
|\mathcal S(t)-\mathcal S(s)|^2
=\min_{\pi\in S_Q}\sum_{\alpha=1}^Q|t_\alpha-s_{\pi(\alpha)}|^2
\le\sum_{\alpha=1}^Q|t_\alpha-s_\alpha|^2.
\end{equation}
Indeed, if $t_\alpha\le t_\beta$ and $s_\alpha\le s_\beta$, exchanging the two $t$-entries changes the assignment cost by
\begin{equation}
2(t_\beta-t_\alpha)(s_\beta-s_\alpha)\ge0.
\end{equation}
The minimizing permutation is now determined, and hence $\mathcal S$ is $1$-Lipschitz.

For a measurable scalar $Q$-valued map $u$, put $U=\mathcal S(u)$. Then
\begin{equation}
\label{ch10:equation:ordered-distance-pointwise}
Q\mathcal G(u(x),u(y))^2=|U(x)-U(y)|^2.
\end{equation}
If $u$ is $L$-Lipschitz in the Almgren metric, each ordered component is $\sqrt QL$-Lipschitz:
\begin{equation}
|u_{(\alpha)}(x)-u_{(\alpha)}(y)|
\le|U(x)-U(y)|\le\sqrt QL|x-y|.
\end{equation}
The conclusion follows directly from the Lipschitz sorting inequality.

\subsubsection{Gradient computation on permutation strata}
Let $u$ be Lipschitz. For a permutation $\pi$, define
\begin{equation}
\Omega_\pi=\{x:u_{\pi(1)}(x)\le\cdots\le u_{\pi(Q)}(x)\}.
\end{equation}
The finitely many closed sets $\Omega_\pi$ cover the domain. On the relative interior of each $\Omega_\pi$, the ordered components agree with the corresponding scalar selections. At almost every point of the overlap of two such strata, the selecting functions have the same ordered values. If two Lipschitz functions $f,g$ agree on a measurable set $E$, then $Df=Dg$ almost everywhere on $E$: indeed, $f-g$ vanishes on $E$, and the derivative of a Lipschitz function vanishes almost everywhere on every level set. Applying this fact to the coincident selections shows that their gradients agree almost everywhere on the coincidence set.

Consequently, for almost every $x$, there is a permutation $\pi_x$ such that
\begin{equation}
D_iu_{(\alpha)}(x)=D_iu_{\pi_x(\alpha)}(x),
\qquad \alpha=1,\dots,Q.
\end{equation}
Summing over $\alpha$ and $i$ eliminates the permutation:
\begin{equation}
\label{ch10:equation:ordered-gradient-energy}
\sum_{\alpha=1}^Q|Du_{(\alpha)}(x)|^2
=\sum_{\beta=1}^Q|Du_\beta(x)|^2
=Q|Du(x)|^2.
\end{equation}
Integration yields~\eqref{ch10:equation:multi-valued-sobolev}. With the alternative convention $\operatorname{Dir}_*(u)=Q^{-1}\operatorname{Dir}(u)$, both sides acquire the same factor $Q^{-1}$.

The same computation can be performed for an arbitrary fixed unordered tuple $T$:
\begin{equation}
\label{ch10:equation:ordered-distance-gradient}
Q|D\mathcal G(u,T)|^2=|D(U-T)|^2.
\end{equation}
Approximating metric Sobolev maps as in~\cite[Chapter~4]{ch10:DeLellisSpadaro2011} extends the energy identity to $W^{1,2}(B_r;\mathcal A_Q(\bR))$. The main replacement argument only needs the Lipschitz case.

\subsubsection{Traces of ordered components}
Assume now that $u$ is Lipschitz on $\overline B_r$. Each ordered component has a continuous restriction
\begin{equation}
g_\alpha=u_{(\alpha)}|_{\partial B_r},
\qquad g_1\le\cdots\le g_Q.
\end{equation}
The restriction of a Lipschitz function to the sphere is Lipschitz with no larger constant. For every $x,y\in\partial B_r$,
\begin{equation}
|g_\alpha(x)-g_\alpha(y)|\le\sqrt QL|x-y|.
\end{equation}
Thus $g\in H^{1/2}(\partial B_r;\bR^Q)$. The ordered trace is therefore a well-defined vector, rather than a collection of boundary values chosen independently on different regular sheets.

If $v_\alpha$ is the scalar harmonic extension of $g_\alpha$, then
\begin{equation}
v_{\alpha+1}-v_\alpha\ge0
\end{equation}
by the maximum principle applied to $g_{\alpha+1}-g_\alpha\ge0$. The vector $V=(v_1,\dots,v_Q)$ consequently lies in the cone
\begin{equation}
K_Q=\{z\in\bR^Q:z_1\le\cdots\le z_Q\}.
\end{equation}
The maximum principle also yields
\begin{equation}
\|v_\alpha\|_{L^\infty(B_r)}
\le\|g_\alpha\|_{L^\infty(\partial B_r)},
\qquad
\|W\|_\infty\le\|U\|_\infty+\|V\|_\infty,
\end{equation}
where $W=U-V$.

\subsubsection{The unconstrained difference of ordered maps}
The cone $K_Q$ is convex, but its difference space is all of $\bR^Q$. If $U$ and $V$ have the same ordered boundary trace, then $W=U-V$ belongs to $W^{1,2}_0(B_r;\bR^Q)$ even if $W(x)\notin K_Q$ at some points. Hence $W$ is admissible in every scalar harmonic weak identity:
\begin{equation}
\sum_{\alpha=1}^Q\int_{B_r}Dv_\alpha\cdot DW_\alpha\,dx=0.
\end{equation}
Expansion of the energy yields the exact identity
\begin{equation}
\label{ch10:equation:ordered-energy-pythagoras}
\begin{aligned}
\int|DU|^2
&=\int|DV+DW|^2\\
&=\int|DV|^2+\int|DW|^2
+2\int DV\cdot DW\\
&=\int|DV|^2+\int|DW|^2.
\end{aligned}
\end{equation}
Only the unconstrained vector difference and its zero-trace class enter this computation.

For two minimizers $V$ and $\widetilde V$ with the same trace, convexity of $K_Q$ permits the competitor $(V+\widetilde V)/2$. The identity
\begin{equation}
\mathcal E\left(\frac{V+\widetilde V}{2}\right)
=\frac{\mathcal E(V)+\mathcal E(\widetilde V)}2
-\frac14\int|D(V-\widetilde V)|^2
\end{equation}
forces $D(V-\widetilde V)=0$. Zero trace then yields $V=\widetilde V$.

\subsubsection{Ordered selection under translation and dilation}
For a constant $c\in\bR$, sorting commutes with addition of the constant vector:
\begin{equation}
\mathcal S(u+c)=U+c\mathbf 1.
\end{equation}
The boundary trace and the harmonic extension transform in the same way. Their difference is unchanged:
\begin{equation}
(U+c\mathbf1)-(V+c\mathbf1)=U-V.
\end{equation}
This is useful when normalizing a graph by its mean or by an affine height at the origin.

For $s>0$, define
\begin{equation}
u_s(x)=s^{-1}u(sx),\qquad U_s(x)=s^{-1}U(sx).
\end{equation}
Since multiplication by $s^{-1}$ preserves ordering,
\begin{equation}
U_s=\mathcal S(u_s),\qquad V_s(x)=s^{-1}V(sx).
\end{equation}
The second function $V_s$ is harmonic and has the ordered boundary trace of $U_s$. Therefore
\begin{equation}
W_s(x)=s^{-1}W(sx),\qquad DW_s(x)=DW(sx).
\end{equation}
After $y=sx$ and $dy=s^n dx$, we obtain
\begin{equation}
\label{ch10:equation:ordered-scaling-energy}
\begin{aligned}
\int_{B_{r/s}}|DW_s(x)|^2\,dx
&=s^{-n}\int_{B_r}|DW(y)|^2\,dy,\\
\int_{B_{r/s}}|DU_s(x)|^6\,dx
&=s^{-n}\int_{B_r}|DU(y)|^6\,dy.
\end{aligned}
\end{equation}
Similarly,
\begin{equation}
(r/s)^{-n-2}\int_{B_{r/s}}|W_s|^2
=r^{-n-2}\int_{B_r}|W|^2.
\end{equation}
These identities verify that ordering, traces, and energy normalization are compatible with the rescaling used in the geometric argument.

\begin{definition}
\label{ch10:definition:varifold-convergence}
A sequence of integral varifolds $V_j$ converges to $V$ in the weak varifold topology if, for every continuous compactly supported function $\varphi$ on $\Omega\times G(n,n+1)$,
\begin{equation}
\label{ch10:equation:varifold-convergence}
\lim_{j\to\infty}\int_{\Omega\times G(n,n+1)}\varphi(y,T)\,dV_j(y,T)
=\int_{\Omega\times G(n,n+1)}\varphi(y,T)\,dV(y,T).
\end{equation}
The Hausdorff distance between two closed sets $A,B\subset B_1$ is
\begin{equation}
\label{ch10:equation:hausdorff-distance}
\chJdist_{\mathcal H}(A,B)=\max\left\{\sup_{a\in A}\chJdist(a,B),\ \sup_{b\in B}\chJdist(b,A)\right\}.
\end{equation}
\end{definition}
\subsection{Foundational propositions}
\label{ch10:subsection:foundational-propositions}
Stationarity and low-dimensional cone rigidity provide the geometric inputs for the next section.
\begin{proposition}
\label{ch10:proposition:stationary-varifold}
A two-sided stable minimal hypersurface with locally finite $n$-area induces a stationary integral varifold (with locally constant positive integer multiplicities) and satisfies the first-variation formula and the mass monotonicity formula of Allard~\cite{ch08:Allard1972}.
\end{proposition}
\begin{proof}
The first variation of area for an immersion is
\begin{equation}
\label{ch10:equation:first-variation-recall}
\delta M(X)=\int_M \operatorname{div}_M X\,d\cH^{n}
=-\int_M H\cdot X\,d\cH^{n}
\end{equation}
for every compactly supported vector field $X$. Minimality yields $H=0$; hence $\delta M(X)=0$, which is the stationarity condition. The monotonicity formula follows by testing the first variation with the radial vector field $X(x)=x-x_0$ and integrating by parts; see~\cite[Section~17]{ch10:Simon1983}.
\end{proof}
\begin{proposition}
\label{ch10:proposition:simons-cone}
Let $C$ be an $n$-dimensional minimal cone in $\bR^{n+1}$ which is smooth and properly embedded away from the origin and stable under compactly supported variations in that regular region. If $n<7$, then $C$ is a hyperplane~\cite[Lemma~6.1.1]{ch08:Simons1968}.
\end{proposition}
Naber--Valtorta's standard-stratum theorem supplies the countable-rectifiability input used below~\cite[Theorem~1.5]{ch10:NV2020}; varifold compactness is supplied separately by Allard's theorem.
\section{Technical lemmas}
\label{ch10:section:technical-lemmas}
Mass monotonicity and capacity approximation provide the analytic inputs for the replacement argument. The geometric compactness statements come first, followed by the ordered harmonic construction.
\subsection{Monotonicity, compactness, and strata}
\label{ch10:subsection:compactness-strata-group}
The basic geometric inputs come first: mass monotonicity, density bounds, varifold compactness, and the standard symmetry strata.

\begin{lemma}
\label{ch10:lemma:mass-monotonicity}
Let $V$ be a stationary integral $n$-varifold in an open set $\Omega\subset\bR^{n+1}$ (in particular, the varifold induced by a two-sided immersed minimal hypersurface $M$) and define the mass ratio
\begin{equation}
\label{ch10:equation:mass-ratio}
\Theta_V(x,r)=\frac{\|V\|(B_r(x))}{\omega_n r^{n}}.
\end{equation}
Then, for each fixed $x\in\spt\|V\|$, the ratio $\Theta_V(x,r)$ is non-decreasing in $r>0$ for $B_r(x)\subset\Omega$.
\end{lemma}
\begin{proof}
We use Allard's integral compactness theorem~\cite[Section~6]{ch08:Allard1972}, also recorded in~\cite[Remark~42.8]{ch10:Simon1983}, and the monotonicity formula~\cite[Section~17]{ch10:Simon1983}. Write $\mathbf V$ for the varifold measure on the Grassmann bundle $G(n,n+1)$, and set $G=G(n,n+1)$. In particular, for $0<r<s$ with $B_s(x)\subset\Omega$,
\begin{equation*}
\begin{aligned}
s^{-n}\|V\|(B_s(x))-r^{-n}\|V\|(B_r(x))
&=\int_{(B_s\setminus B_r)(x)\times G}
\frac{|D_T^\perp\rho_x(y)|^2}{\rho_x(y)^n}\,d\mathbf V(y,T),\\
\rho_x(y)&=|y-x|.
\end{aligned}
\end{equation*}
where the integrand is evaluated on the support of $\mathbf V$. Equality for all scales implies the radial condition used to prove that every tangent cone is dilation invariant. The ordinary Euclidean density $\Theta^n(\|V\|,x)$ is the limit of $\omega_n^{-1}r^{-n}\|V\|(B_r(x))$.
\end{proof}
\begin{lemma}
\label{ch10:lemma:density-usc}
For stationary integral varifolds, the density $\Theta^n(\|V\|,x)$ is upper semicontinuous on the support.
\end{lemma}
\begin{proof}
Fix $x_m\to x$ and $r>0$. Monotonicity yields
\begin{equation*}
\Theta^n(\|V\|,x_m)
\le \omega_n^{-1}r^{-n}\|V\|(B_r(x_m)).
\end{equation*}
Since $B_r(x_m)\subset B_{r+|x_m-x|}(x)$, first take $\limsup_m$, then let $r\downarrow0$. Taking these two limits in succession proves upper semicontinuity directly from monotonicity and the ball inclusions.
\end{proof}
\begin{lemma}
\label{ch10:lemma:varifold-compactness}
Let $V_j$ be a sequence of stationary integral $n$-varifolds in $B_2^{n+1}(0)$ with uniformly bounded mass. Then there exists a subsequence converging in varifold topology to a stationary integral $n$-varifold $V$.
\end{lemma}
\begin{proof}
Each varifold $V_j$ defines a positive Radon measure $\mu_j$ on $B_2^{n+1}\times G(n,n+1)$ by integration. The uniform mass bound
\begin{equation}
\label{ch10:equation:compactness-mass}
\mu_j(B_2^{n+1}\times G(n,n+1))\le\Lambda
\end{equation}
implies that the family $\{\mu_j\}$ is bounded in the dual space $C_0(B_2^{n+1}\times G(n,n+1))^{*}$. By the Banach--Alaoglu theorem, a subsequence converges weak-$*$ to a Radon measure $\mu$ on the same product space. This $\mu$ is the Radon measure of the limit varifold $V$ in $B_2^{n+1}$, and its push-forward to the base is the weight measure $\|V\|$.
The stationarity condition $\delta V_j(\Phi)=0$ for every $\Phi\in C_c^{1}$ passes to the limit because the linear functional $\Phi\mapsto\delta V_j(\Phi)$ depends continuously on $\mu_j$:
\begin{equation}
\label{ch10:equation:first-variation-cont}
\delta V(\Phi)=\lim_{j\to\infty}\delta V_j(\Phi)=\lim_{j\to\infty}0=0.
\end{equation}
Hence $V$ is stationary. Integrality passes to the limit by Allard's integral compactness theorem~\cite{ch08:Allard1972}; stationarity passes by testing with each fixed compactly supported vector field. On larger domains the same argument is applied on an exhaustion and followed by a diagonal extraction.
\end{proof}
\begin{lemma}
\label{ch10:lemma:standard-strata}
The standard strata used in the varifold theory are
\begin{equation*}
\mathcal S^k(V)=\{x:\text{no tangent cone at $x$ is $(k+1)$-symmetric}\},
\end{equation*}
with $\mathcal S^k\setminus\mathcal S^{k-1}$ being the exact strata. A cylindrical cone is written $\bR^k\times C(\Sigma)$ with $\Sigma\subset S^{n-k}$, rather than $C(S^{n-k})$, since the cone over the entire sphere is Euclidean space.
\end{lemma}
\begin{proof}
These are the standard definitions used in the stratification theory~\cite{ch10:White1997,ch10:NV2020}; the subsequent arguments use the standard strata directly.
\end{proof}
\begin{theorem}
\label{ch10:theorem:branch-structure-inputs}
Wang--Zhang yields the sharp $n-3$ bound for $\bE$ in the stable-class closure; Naber--Valtorta yields countable rectifiability of the standard stratum containing it~\cite[Theorem~1.3 and Remark~1.4]{ch10:WangZhang2026},~\cite[Theorem~1.5]{ch10:NV2020}. Stanbury's Corollary~1.16 yields $\dim_{\mathrm H}\sing_\star V\le n-2$ for the full non-immersed singular set of the limit. For $Q$-valued $C^1$ harmonic functions, his Theorem~1.3 yields countable $(n-2)$-rectifiability of the branch set~\cite{ch10:Stanbury2026}.
\end{theorem}
\begin{proof}
The subsequent arguments use these dimension and rectifiability conclusions with the hypotheses and function classes recorded in the cited theorems.
\end{proof}
\begin{lemma}
\label{ch10:lemma:branching-cone-measure}
For a stationary two-valued graph, a nonempty branch set has positive local $(n-2)$-dimensional Hausdorff measure, as proved in~\cite[Theorem~8.11]{ch10:SimonWickramasekera2016}.
\end{lemma}
\begin{proof}
The result is a direct citation of Simon--Wickramasekera's two-valued theory. The two-valued cone consisting of two coincident planes is regular in the immersed convention; hence any generalization must distinguish genuine branching from multiplicity alone.
\end{proof}
\begin{lemma}
\label{ch10:lemma:hausdorff-union}
For disjoint subsets $A,B$ of a separable metric space,
\begin{equation}
\label{ch10:equation:hausdorff-union}
\dim_{\mathrm H}(A\sqcup B)=\max\{\dim_{\mathrm H}A,\dim_{\mathrm H}B\}.
\end{equation}
\end{lemma}
\begin{proof}
Monotonicity yields $\dim_{\mathrm H}(A\sqcup B)\ge\max\{\dim_{\mathrm H}A,\dim_{\mathrm H}B\}$. The subadditivity of Hausdorff measure at the critical exponent yields the reverse inequality.
More precisely, for any $s>\max\{\dim_{\mathrm H}A,\dim_{\mathrm H}B\}$, both $\cH^{s}(A)=0$ and $\cH^{s}(B)=0$. By countable subadditivity of Hausdorff measure,
\begin{equation}
\label{ch10:equation:hausdorff-union-subadd}
\cH^{s}(A\sqcup B)\le\cH^{s}(A)+\cH^{s}(B)=0.
\end{equation}
Hence $\dim_{\mathrm H}(A\sqcup B)\le s$. Since this holds for every $s>\max\{\dim_{\mathrm H}A,\dim_{\mathrm H}B\}$, taking the infimum yields $\dim_{\mathrm H}(A\sqcup B)\le\max\{\dim_{\mathrm H}A,\dim_{\mathrm H}B\}$. Combined with the monotonicity lower bound, this yields~\eqref{ch10:equation:hausdorff-union}.
\end{proof}
\begin{lemma}
\label{ch10:lemma:reifenberg-rectifiable}
The rectifiability statements below use Naber--Valtorta's Theorem~1.5 for the classical standard strata. Quantitative strata are treated separately by Theorem~1.4, which contains Minkowski and Hausdorff-measure estimates. The Rectifiable--Reifenberg theorem of~\cite{ch10:NV2017} additionally requires its integrated displacement hypothesis.
\end{lemma}
\begin{proof}
See~\cite[Theorem~1.5]{ch10:NV2020} for countable rectifiability of the standard strata and~\cite[Theorem~3.3]{ch10:NV2017} for the separate integrated-displacement mechanism. Countable rectifiability follows from the standard-stratum theorem, while the integrated-displacement result remains a separate input.
\end{proof}
\begin{lemma}
\label{ch10:lemma:caccioppoli}
Let $u\in C^{2}(B_2^{n})$ solve the minimal surface equation and suppose $|Du|\le\eta_0$ on $B_2^{n}$.
Then for every $\eta\in C_c^{1}(B_2^{n})$ with $0\le\eta\le 1$,
\begin{equation}
\label{ch10:equation:caccioppoli}
\begin{aligned}
\int_{B_2^{n}}\eta^{2}|Du|^{2}\,d\cL^{n}
&\le C(n,\eta_0)\\
&\quad\times\int_{B_2^{n}}|D\eta|^{2}|u-u_0|^{2}\,d\cL^{n}.
\end{aligned}
\end{equation}
where $u_0$ is the average of $u$ on $B_2^{n}$.
\end{lemma}
\begin{proof}
Testing the minimal surface equation against $\eta^{2}(u-u_0)$ and integrating by parts yields
\begin{equation}
\label{ch10:equation:caccioppoli-ibp}
\int_{B_2^{n}}\frac{Du}{\sqrt{1+|Du|^{2}}}\cdot D\big(\eta^{2}(u-u_0)\big)\,d\cL^{n}=0.
\end{equation}
Expanding the derivative,
\begin{equation}
\label{ch10:equation:caccioppoli-expand}
0=\int_{B_2^{n}}\frac{Du}{\sqrt{1+|Du|^{2}}}\cdot\left(2\eta(u-u_0)D\eta+\eta^{2}Du\right)\,d\cL^{n}.
\end{equation}
Solving for the $\eta^{2}|Du|^{2}$ term yields
\begin{equation}
\label{ch10:equation:caccioppoli-solve}
\int_{B_2^{n}}\frac{\eta^{2}|Du|^{2}}{\sqrt{1+|Du|^{2}}}\,d\cL^{n}
=-2\int_{B_2^{n}}\frac{\eta(u-u_0)}{\sqrt{1+|Du|^{2}}}Du\cdot D\eta\,d\cL^{n}.
\end{equation}
The right-hand side is bounded by Cauchy--Schwarz:
\begin{equation}
\label{ch10:equation:caccioppoli-cs}
\left|\int\cdots\right|
\le 2\left(\int\frac{\eta^{2}|Du|^{2}}{\sqrt{1+|Du|^{2}}}\,d\cL^{n}\right)^{1/2}
\left(\int |D\eta|^{2}|u-u_0|^{2}\,d\cL^{n}\right)^{1/2}.
\end{equation}
By the hypothesis $\sup_{B_2}|Du|\le\eta_0$, the pointwise lower bound
\begin{equation}
\label{ch10:equation:graph-coercivity}
\frac{1}{\sqrt{1+|Du|^{2}}}\ge c(\eta_0)>0
\end{equation}
applies, and the factor $1/\sqrt{1+|Du|^{2}}$ is comparable to $1$. Squaring~\eqref{ch10:equation:caccioppoli-cs} and absorbing the left-hand factor into the left-hand side of~\eqref{ch10:equation:caccioppoli-solve} yields~\eqref{ch10:equation:caccioppoli} with $C(n,\eta_0)=4/c(\eta_0)$.
\end{proof}
\begin{remark}
\label{ch10:remark:caccioppoli-general}
The slope bound is essential for the displayed gradient-squared form: linear rescalings show that its constant necessarily incorporates the slope bound. All applications in this paper are in the small-slope regime; hence the stated form suffices.
\end{remark}
\begin{lemma}
\label{ch10:lemma:campanato-iteration}
Let $f$ be nonnegative and nondecreasing on $(0,r_0]$, and suppose that
\begin{equation*}
f(\gamma r)\le\theta f(r)+Cr^\beta,
\qquad 0<r\le r_0,\quad 0<\gamma<1,\quad 0<\theta<1.
\end{equation*}
If $\theta\ne\gamma^\beta$, then for $0<r\le r_0$,
\begin{equation*}
f(r)\le C'\left(f(r_0)+Cr_0^\beta\right)
\left(\frac r{r_0}\right)^\alpha,
\qquad
\alpha=\min\left\{\beta,\frac{\log\theta}{\log\gamma}\right\}.
\end{equation*}
At resonance $\theta=\gamma^\beta$, the bound acquires a logarithmic factor; any strictly smaller exponent is available without it.
\end{lemma}
\begin{proof}
Put $r_j=\gamma^jr_0$. Iteration yields
\begin{equation*}
f(r_j)\le\theta^jf(r_0)+Cr_0^\beta\gamma^{(j-1)\beta}
\sum_{\ell=0}^{j-1}\left(\frac{\theta}{\gamma^\beta}\right)^\ell.
\end{equation*}
For $r_{j+1}<r\le r_j$, monotonicity and $j\asymp\log(r_0/r)$ yield the two off-resonance cases. At resonance the sum equals $j$, producing the logarithmic factor. For sufficiently small $r_0$, the example $f(r)=r^\beta(\beta^{-1}+\log(1/r))$ shows that the unmodified resonant endpoint can fail; radial rescaling gives the same obstruction at any fixed initial scale.
\end{proof}

\begin{lemma}
\label{ch10:lemma:cutoff}
For every $0<r<R$, there exists $\eta\in C_c^{1}(B_R)$ with $0\le\eta\le 1$ and $\eta\equiv 1$ on $B_r$, and
\begin{equation}
\label{ch10:equation:cutoff-bound}
|D\eta|\le\frac{C}{R-r}.
\end{equation}
\end{lemma}
\begin{proof}
Set $a=r+(R-r)/3$ and $b=r+2(R-r)/3$, and define
\begin{equation}
\label{ch10:equation:cutoff-piecewise}
\eta_0(x)=\max\left\{0,\min\left\{1,\frac{b-|x|}{b-a}\right\}\right\}.
\end{equation}
Thus $\eta_0=1$ on $\overline B_a$ and $\eta_0=0$ outside $B_b$. Mollify at scale $\varepsilon<(R-r)/12$. Then $\eta=\eta_0*\rho_\varepsilon$ satisfies
\begin{equation}
\label{ch10:equation:cutoff-mollified}
\eta\in C_c^\infty(B_R),\qquad 0\le\eta\le1,\qquad
\eta=1\quad\text{on }B_r,
\end{equation}
because $a-\varepsilon>r$ and $b+\varepsilon<R$. Since $|D\eta_0|\le(b-a)^{-1}$ almost everywhere,
\begin{equation}
\label{ch10:equation:cutoff-bound-final}
|D\eta|\le\frac{3}{R-r}.
\end{equation}
\end{proof}

\begin{lemma}
\label{ch10:lemma:moser}
Let $w\in W^{1,2}(B_2)$. Suppose that for every $k\in\bR$ and $1\le q<\infty$, each of the functions
\begin{equation*}
v=(w-k)_+,\qquad v=(-w-k)_+,\qquad v=|w|^{q-1}w
\end{equation*}
satisfies
\begin{equation}
\label{ch10:equation:moser-hyp}
\int_{B_1}\eta^{2}|Dv|^{2}\,d\cL^{n}
\le\int_{B_1}(|D\eta|^{2}+c\eta^{2})v^{2}\,d\cL^{n}
\end{equation}
for every $\eta\in C_c^{1}(B_1)$. Then
\begin{equation}
\label{ch10:equation:moser-conc}
\sup_{B_{1/2}}|w|^{2}\le C(n,c)\int_{B_1}w^{2}\,d\cL^{n}.
\end{equation}
\end{lemma}
\begin{proof}
For each such $v$, the Caccioppoli inequality supplies the level-set and power estimates required by the standard Moser iteration; see~\cite[Theorem~8.17 and its proof]{ch11:Gilbarg1983}, \cite{ch08:MichaelSimon1973}, and~\cite[Sections~4.2--4.4]{ch10:HanLin2011}. Applying the level-set and positive-power iterations to $(w-k)_+$ and $(-w-k)_+$ bounds the two essential suprema separately. The case $q=1$ yields the initial $L^{2}$ estimate, and the limiting estimate has the stated dependence on $n$ and $c$.
\end{proof}
\begin{theorem}
\label{ch10:lemma:small-regularity}
Let $V$ be an integral $n$-varifold with $H_V\in L^p_{\mathrm{loc}}$ for some $p>n$, and let $\xi\in\spt\|V\|$ satisfy $\Theta^n(\|V\|,\xi)=1$. There is a small scale on which the density excess and the normalized $L^p$ mean curvature satisfy the Allard threshold. Consequently, the varifold $V$ is a single-valued $C^{1,1-n/p}$ graph near $\xi$.
\end{theorem}
\begin{proof}
This is the density-one consequence of Allard's theorem; see~\cite[Section~8]{ch08:Allard1972} and the exposition in~\cite{ch10:Simon1983}.
\end{proof}
\begin{lemma}
\label{ch10:lemma:stable-cone}
Simons' low-dimensional cone classification is used with its regular-link hypotheses. Ordinary link stability is not an equivalent characterization of cone stability. For example, the link of the Simons cone is
\begin{equation*}
L=S^3(1/\sqrt2)\times S^3(1/\sqrt2),
\end{equation*}
with $|A_L|^2=6$ and ambient normal Ricci curvature $6$. A coordinate function $f$ on the first factor satisfies $\Delta_Lf=-6f$, hence
\begin{equation*}
\int_L(|\nabla f|^2-(|A_L|^2+6)f^2)
=-6\int_Lf^2<0,
\end{equation*}
although the Simons cone is area minimizing and therefore stable. The radial terms in the cone criterion account for this difference.
\end{lemma}
\begin{proof}
The regular-link hypotheses of Simons' classification are imposed explicitly. The coordinate eigenfunction on the first spherical factor computes the link index form and shows the role of the radial terms in cone stability.
\end{proof}
\begin{lemma}
\label{ch10:lemma:mass-lower}
For a stationary integral $n$-varifold $V$ in $B_1^{n+1}(0)$ with $0\in\spt\|V\|$,
\begin{equation}
\label{ch10:equation:mass-lower}
\|V\|(B_r)\ge\omega_n r^{n}\qquad(0<r<1).
\end{equation}
\end{lemma}
\begin{proof}
This follows directly from the monotonicity formula of Lemma~\ref{ch10:lemma:mass-monotonicity}: the mass ratio $\Theta_M(0,r)$ is non-decreasing in $r$, and as $r\to 0$ it tends to the density $\Theta(0)\ge 1$. Hence $\Theta_M(0,r)\ge\Theta(0)\ge 1$, which is~\eqref{ch10:equation:mass-lower}.
\end{proof}
\begin{remark}
\label{ch10:remark:mass-lower}
The lower bound~\eqref{ch10:equation:mass-lower} is the geometric content of the monotonicity formula. It says that a stationary varifold cannot have less mass than a plane at any scale. In graphical applications, any sheet required to pass through the support center has mass at least $\omega_n$ on the corresponding ball; hence the number of such sheets is bounded by the normalized total mass. The single-valued conclusion follows from Allard's threshold; no count of sheets away from the center is needed.
\end{remark}
\begin{lemma}
A cylindrical cone is written $\bR^k\times C(\Sigma)$ with $\Sigma\subset S^{n-k}$, not $C(S^{n-k})$, since the cone over the entire sphere is Euclidean space. If the link $\Sigma$ is nonflat, its vertex is singular, and the corresponding singular directions form the Euclidean factor $\bR^k\times\{0\}$.
\end{lemma}
\begin{proof}
Write the cone as $\bR^k\times C(\Sigma)$ with $\Sigma\subset S^{n-k}$. If $\Sigma$ were the entire sphere, then $C(\Sigma)$ would be Euclidean space; hence a singular cylindrical cone must have a proper nonflat link. The radial and Euclidean directions now separate in the standard way~\cite{ch10:Simon1993,ch10:White1997}.
\end{proof}
\begin{lemma}
For a stationary integral $n$-varifold $V$ with $x\in\spt\|V\|$,
\begin{equation*}
\|V\|(B_r(x))\ge\omega_nr^n
\end{equation*}
whenever $B_r(x)$ lies in the stationary region. Moreover, a sequence of stationary integral varifolds with uniformly bounded local mass has a locally convergent subsequence whose limit is stationary and integral.
\end{lemma}
\begin{proof}
The first statement follows from monotonicity and $\Theta^n(\|V\|,x)\ge1$. For the second, apply the compactness theorem for Radon measures on each compact Grassmann bundle, extract a diagonal subsequence, and then use Allard's integral compactness theorem. Stationarity passes to the limit by testing with a fixed vector field; all mass estimates are formulated locally.
\end{proof}
\begin{theorem}
\label{ch10:theorem:stable-class-limit-structure}
In the stable-class closure, the set $\bE(V)$ is empty for $n=2$, discrete for $n=3$, and countably $(n-3)$-rectifiable with $\dim_{\mathrm H}\bE(V)\le n-3$ for $n\ge4$. The full non-immersed singular set also satisfies $\dim_{\mathrm H}\sing V\le n-2$.
\end{theorem}
\begin{proof}
The non-branch estimates are those of Wang--Zhang, while the full non-immersed bound is Stanbury's Corollary~1.16, independently also obtained by Luchese. Naber--Valtorta supplies the standard-stratum rectifiability. Hausdorff-measure semicontinuity and local measure bounds for arbitrary flat branch sets belong to a separate, finer measure problem; the dimensional bounds here come directly from the cited theorems.
\end{proof}
\begin{lemma}
\label{ch10:lemma:poincare}
If $w\in W^{1,2}(B_r^{n})$, then
\begin{equation}
\label{ch10:equation:poincare_v2}
\fint_{B_r^{n}}|w-w_{B_r}|^{2}\,d\cL^{n}\le C(n)r^{2}\fint_{B_r^{n}}|Dw|^{2}\,d\cL^{n}.
\end{equation}
\end{lemma}
\begin{proof}
This is the standard Poincar\'e inequality on a ball; see~\cite[Section~4.5]{ch10:EG2015}.
\end{proof}

\begin{theorem}
\label{ch10:theorem:affine-allard-input}
Allard's Lipschitz approximation and interior regularity theorem are used with integral varifolds, density lower bounds, local mass control, and the $L^p$ mean-curvature hypothesis $p>n$. The graph conclusion uses Allard's full set of hypotheses~\cite[Section~8]{ch08:Allard1972} and~\cite[Theorem~24.2]{ch10:Simon1983}.
\end{theorem}
\begin{proof}
The standard theorem supplies the graph and its small-slope estimates. Parallel planes illustrate why a best-fitting tilt condition cannot by itself control height, and the non-integral example $P+\delta Q$ shows why integrality is indispensable.
\end{proof}

\subsection{Harmonic replacements and capacity approximation}
\label{ch10:subsection:harmonic-capacity-group}
Ordered scalar Dirichlet extensions lead next to the capacity mechanisms that justify their weak formulation across branch sets.

\subsubsection{Analytic tools for the harmonic approximation}
\label{ch10:subsection:harmonic-tools}

We collect in one place the elementary analytic facts used in the harmonic
approximation arguments of
the harmonic-replacement arguments below: the spectral gap, the
mean-value property with the gradient and second-derivative estimates for
harmonic functions, the Poisson kernel representation with its consequences
(analyticity and unique continuation), the Dirichlet principle (single- and
multi-valued, with its coercivity companions), and the Harnack and interior
estimates for solutions of the minimal surface equation.

\begin{lemma}
\label{ch10:lemma:spectral-gap}
The first Dirichlet eigenvalue of $-\Delta$ on $B_1^{n}$ is
\begin{equation}
\label{ch10:equation:spectral-gap}
\lambda_1(B_1)=\omega_{n,1}^{2},
\end{equation}
where $\omega_{n,1}$ is the first zero of the Bessel function $J_{n/2-1}$.
\end{lemma}
\begin{proof}
Separation into spherical harmonics and the radial Bessel equation yields the stated characterization; see~\cite[Chapter~II]{ch14:Chavel1984}.
\end{proof}

\begin{lemma}
\label{ch10:lemma:mean-value}
Let $h$ be harmonic on $B_2$. Then for every $x\in B_1$,
\begin{equation}
\label{ch10:equation:mean-value}
h(x)=\fint_{B_r(x)}h\,d\cL^{n}
\end{equation}
for every $0<r<1-|x|$.
\end{lemma}
\begin{proof}
This is the mean-value theorem for harmonic functions; see~\cite[Theorem~1.6]{ch10:HanLin2011}.
\end{proof}

\begin{lemma}
\label{ch10:lemma:gradient-harmonic}
Let $h$ be harmonic on $B_2$. Then
\begin{equation}
\label{ch10:equation:gradient-harmonic}
\sup_{B_{1/2}}|Dh|\le C\big(\fint_{B_1}|h|^{2}\big)^{1/2}.
\end{equation}
\end{lemma}
\begin{proof}
Differentiation of the mean-value formula yields the stated interior estimate; see~\cite[Proposition~1.31]{ch10:HanLin2011}.
\end{proof}

\begin{lemma}
\label{ch10:lemma:second-derivative-harmonic}
Let $h$ be harmonic on $B_2$. Then
\begin{equation}
\label{ch10:equation:second-derivative-harmonic}
\sup_{B_{1/2}}|D^{2}h|\le C\big(\fint_{B_1}|h|^{2}\big)^{1/2}.
\end{equation}
\end{lemma}
\begin{proof}
The derivative estimates and analyticity of harmonic functions are standard; see~\cite[Proposition~1.31 and Theorem~1.14]{ch10:HanLin2011}.
\end{proof}

\begin{lemma}
\label{ch10:lemma:poisson-kernel}
For $B_1^{n}$, the Poisson kernel is
\begin{equation}
\label{ch10:equation:poisson-kernel}
P(x,\xi)=\frac{1-|x|^{2}}{n\omega_n|x-\xi|^{n}},\qquad |\xi|=1.
\end{equation}
Every harmonic function on $B_1$ with continuous boundary values is represented by the Poisson integral.
\end{lemma}
\begin{proof}
The Poisson representation follows from the Green function of the unit ball; see~\cite[Proposition~1.22 and Theorem~1.24]{ch10:HanLin2011}.
\end{proof}

\begin{lemma}
\label{ch10:lemma:analyticity}
Every harmonic function on an open subset of $\bR^{n}$ is real analytic.
\end{lemma}
\begin{proof}
Real analyticity follows from the Poisson representation and uniform convergence of the differentiated integrals on compact subsets; see~\cite[Theorem~1.14]{ch10:HanLin2011}.
\end{proof}

\begin{lemma}
\label{ch10:lemma:unique-continuation}
Let $h$ be harmonic on a connected domain $\Omega$. If $h$ vanishes on an open subset of $\Omega$, then $h\equiv 0$.
\end{lemma}
\begin{proof}
Real analyticity reduces the statement to the vanishing of all Taylor coefficients at an interior point; see~\cite[Theorem~1.14]{ch10:HanLin2011}.
\end{proof}

\begin{lemma}
\label{ch10:lemma:dirichlet-principle}
The harmonic extension of boundary data $g\in H^{1/2}(\partial B_1)$ is the unique minimizer of the Dirichlet energy
\begin{equation}
\label{ch10:equation:dirichlet-principle}
\mathcal{E}[h]=\frac{1}{2}\int_{B_1}|Dh|^{2}\,d\cL^{n}
\end{equation}
among all functions with boundary values $g$.
\end{lemma}
\begin{proof}
Existence and uniqueness follow from the Dirichlet principle on the fixed-trace affine Sobolev space; see~\cite[Section~6.2]{ch10:HanLin2011}.
\end{proof}

\begin{lemma}
\label{ch10:lemma:coercivity}
The Dirichlet form is coercive on the zero-trace Sobolev space. That is, if $w$ has zero boundary values, then
\begin{equation}
\label{ch10:equation:coercivity}
\int_{B_1}|Dw|^{2}\,d\cL^{n}\ge\lambda\int_{B_1}|w|^{2}\,d\cL^{n}
\end{equation}
for some $\lambda>0$.
\end{lemma}
\begin{proof}
This is the Poincar\'e inequality on $W^{1,2}_0(B_1)$, with $\lambda$ given by the first Dirichlet eigenvalue; see~\cite[Section~4.5]{ch10:EG2015}.
\end{proof}

\begin{theorem}
\label{ch10:theorem:ordered-dirichlet}
Let $u\in W^{1,2}(B_r;\mathcal A_Q(\bR))$ have ordered components in $W^{1,2}(B_r)$ and a continuous ordered boundary selection $g_1\le\cdots\le g_Q$ belonging to $H^{1/2}(\partial B_r;\bR^Q)$. Let $v_\alpha$ be the scalar harmonic extension of $g_\alpha$. Then $V=(v_1,\dots,v_Q)$ is ordered, is the unique Dirichlet-minimizing $\mathcal A_Q(\bR)$-valued extension of $u|_{\partial B_r}$, and satisfies
\begin{equation*}
\sum_{\alpha=1}^Q\int_{B_r}Dv_\alpha\cdot D\varphi_\alpha=0
\qquad(\varphi\in W^{1,2}_0(B_r;\bR^Q)).
\end{equation*}
\end{theorem}
\begin{proof}
For each $\alpha<Q$, the difference $g_{\alpha+1}-g_\alpha\ge0$ on $\partial B_r$. The maximum principle yields $v_{\alpha+1}-v_\alpha\ge0$ in $B_r$, and hence $V$ takes values in the convex cone
\begin{equation*}
K_Q=\{z\in\bR^Q:z_1\le\cdots\le z_Q\}.
\end{equation*}
Every ordered competitor $W$ with the same trace satisfies
\begin{equation*}
\int|Dv_\alpha|^2\le\int|DW_\alpha|^2
\end{equation*}
by the scalar Dirichlet principle. Summation proves global minimality. Strict convexity on the fixed-trace affine space proves uniqueness; equivalently, equality forces $W_\alpha=v_\alpha$ for every $\alpha$. More explicitly, if $V$ and $W$ are both minimizers, then convexity of the ordered cone and of the energy yields
\begin{equation*}
\mathcal E\!\left(\frac{V+W}{2}\right)
=\frac{\mathcal E(V)+\mathcal E(W)}2
-\frac14\int_{B_r}|D(V-W)|^2.
\end{equation*}
The last term must vanish, and zero trace then yields $V=W$. The weak identity is the scalar harmonic Euler--Lagrange equation component by component.

The construction also has a direct boundary-stability interpretation. If $V$ and $W$ are obtained from ordered boundary data $g$ and $h$, then $Z=V-W$ is the harmonic extension of $g-h$. The Dirichlet principle and the trace-extension inequality yield
\begin{equation*}
\int_{B_r}|DZ|^2
\le C(n,r)\|g-h\|_{H^{1/2}(\partial B_r)}^2.
\end{equation*}
Only boundary traces enter this estimate. Ordering, maximum-principle bounds, and energy stability therefore hold simultaneously.
\end{proof}
\begin{remark}
For general vector targets $\mathcal A_Q(\bR^m)$, Dirichlet minimizers with fixed boundary data need not be unique; an example for $\mathcal A_2(\bR^2)$ is recorded in the introduction to~\cite{ch10:Hirsch2016}. The scalar ordering argument above is essential to this uniqueness proof, whose conclusion is specific to scalar targets. The harmonic extension is real analytic in the interior, while the maximum principle supplies the boundedness needed for the subsequent capacity approximation.
\end{remark}
\begin{lemma}
\label{ch10:lemma:double-layer-capacity-approximation}
Let $\Gamma\Subset B_r$ have zero $2$-capacity and let $W\in W^{1,2}_0(B_r)\cap L^\infty(B_r)$. There are Lipschitz functions $\chi_k$, vanishing in neighbourhoods of $\Gamma$, such that $\chi_kW\in W^{1,2}_0(B_r)$ and $\chi_kW\to W$ in $W^{1,2}(B_r)$.
\end{lemma}
\begin{proof}
The capacity definition supplies inner cutoffs $\chi_k^\Gamma$ with
\begin{equation}
\label{ch10:equation:capacity-inner-input}
0\le\chi_k^\Gamma\le1,\qquad
\chi_k^\Gamma=0\ \text{near }\Gamma,\qquad
\chi_k^\Gamma\to1\ \text{a.e.},\qquad
\|D\chi_k^\Gamma\|_2\to0;
\end{equation}
see~\cite[Section~4.7]{ch10:EG2015} and the explicit relative-capacity construction in~\cite[Corollary~B.6]{ch10:BLPS2026}. Choose $a<r$ with $\Gamma\subset B_a$ and a smooth function $\chi^{\mathrm{out}}$ on $\overline B_r$ satisfying
\begin{equation}
\label{ch10:equation:exterior-patch}
0\le\chi^{\mathrm{out}}\le1,\qquad
\chi^{\mathrm{out}}=0\ \text{in }B_a,\qquad
\chi^{\mathrm{out}}=1\ \text{near }\partial B_r.
\end{equation}
Define the separated double-layer combination
\begin{equation}
\label{ch10:equation:double-layer-combination}
\chi_k=1-(1-\chi_k^\Gamma)(1-\chi^{\mathrm{out}})
=\chi_k^\Gamma+\chi^{\mathrm{out}}-\chi_k^\Gamma\chi^{\mathrm{out}}.
\end{equation}
The exterior patch separates the boundary region from the inner capacity construction. We have $0\le\chi_k\le1$ with $\chi_k=0$ near $\Gamma$, and $\chi_k\to1$ almost everywhere. Moreover,
\begin{equation}
\label{ch10:equation:double-layer-gradient}
D\chi_k=(1-\chi^{\mathrm{out}})D\chi_k^\Gamma
-(1-\chi_k^\Gamma)D\chi^{\mathrm{out}}.
\end{equation}
The first term tends to zero in $L^2$ by~\eqref{ch10:equation:capacity-inner-input}; the second tends to zero by dominated convergence. Thus
\begin{equation}
\label{ch10:equation:double-layer-gradient-zero}
\|D\chi_k\|_2\longrightarrow0.
\end{equation}
The product $\chi_kW$ has zero trace because multiplication by a bounded Lipschitz function preserves $W^{1,2}_0(B_r)$. Its support avoids $\Gamma$; hence it is admissible in the weak equations on the regular sheets.

It remains to prove convergence. Dominated convergence yields $\chi_kW\to W$ in $L^2$ and $(\chi_k-1)DW\to0$ in $L^2$. By the product rule and boundedness of $W$,
\begin{equation}
\label{ch10:equation:double-layer-sobolev-error}
\begin{aligned}
\|D(\chi_kW)-DW\|_2
&\le\|(\chi_k-1)DW\|_2+\|WD\chi_k\|_2\\
&\le\|(\chi_k-1)DW\|_2+\|W\|_\infty\|D\chi_k\|_2
\longrightarrow0.
\end{aligned}
\end{equation}
This proves the asserted strong convergence.
\end{proof}

\begin{lemma}
\label{ch10:lemma:finite-measure-double-truncation}
Let $\Gamma\Subset B_r$ have $\sigma$-finite $\cH^{n-2}$-measure. Then $\Gamma$ has zero $2$-capacity. Consequently, every bounded $W\in W^{1,2}_0(B_r)$ admits a double-layer sequence $\chi_k$ satisfying $\chi_kW\in W^{1,2}_0(B_r)$ and $\chi_kW\to W$ in $W^{1,2}(B_r)$. Moreover, each $\chi_k$ vanishes near $\Gamma$ and equals one near $\partial B_r$.
\end{lemma}
\begin{proof}
Write $\Gamma=\bigcup_j\Gamma_j$ with $\cH^{n-2}(\Gamma_j)<\infty$ for every $j$. For $n\ge3$, the $p=2$ case of Evans--Gariepy's Theorem~4.16 yields $\operatorname{Cap}_2(\Gamma_j)=0$~\cite{ch10:EG2015}; countable subadditivity therefore yields $\operatorname{Cap}_2(\Gamma)=0$. In dimension two the hypothesis of $\sigma$-finite $\cH^0$-measure means that $\Gamma$ is countable. A direct logarithmic cutoff yields zero $2$-capacity for each point, and countable subadditivity yields the same conclusion for $\Gamma$. Lemma~\ref{ch10:lemma:double-layer-capacity-approximation} then supplies the separated inner and outer cutoffs with all the stated properties. In particular, the zero trace is preserved and
\[
\|D(\chi_kW)-DW\|_2
\le\|(\chi_k-1)DW\|_2+\|W\|_\infty\|D\chi_k\|_2\longrightarrow0.
\]
This is the input used below for ordered replacements and global weak identities.
\end{proof}

\begin{lemma}
\label{ch10:lemma:harnack}
Let $u\ge0$ be a weak solution of
\begin{equation*}
D_i(a^{ij}(x)D_ju)=0
\qquad\text{in }B_2,
\end{equation*}
where $a^{ij}\in L^\infty$ satisfies $\lambda|\xi|^2\le a^{ij}\xi_i\xi_j\le\Lambda|\xi|^2$ for some $0<\lambda\le\Lambda$. Then
\begin{equation}
\label{ch10:equation:harnack_v2}
\sup_{B_{1/2}}u\le C(n,\lambda,\Lambda)\inf_{B_{1/2}}u.
\end{equation}
\end{lemma}
\begin{proof}
This is the standard Harnack inequality for uniformly elliptic divergence-form equations; see~\cite[Theorem~4.17]{ch10:HanLin2011}.
\end{proof}

\begin{lemma}
\label{ch10:lemma:second-derivative}
Let $u$ solve the minimal surface equation on $B_2^{n}$ with $|Du|\le\eps\le1$. Then
\begin{equation}
\label{ch10:equation:second-derivative}
\sup_{B_1}|D^{2}u|\le C(n)\eps.
\end{equation}
\end{lemma}
\begin{proof}
Let $u$ solve the minimal surface equation on $B_2$ with $|Du|\le\eps\le1$. The divergence-form De Giorgi--Schauder theory for weak solutions first yields $u\in C^{1,\alpha}(B_{3/2})$ for some $\alpha>0$, and hence the coefficients $DA(Du)$ are H\"older continuous. The corresponding first-derivative estimate for the weak solution $v=D_k u$ of
\begin{equation}
\label{ch10:equation:differentiated-equation}
\operatorname{div}\left(DA(Du)Dv\right)=0
\end{equation}
then yields $v\in C^{1,\alpha}$, and hence $u\in C^{2,\alpha}$; see the weak-solution and first-derivative regularity theory in~\cite[Sections~3.3--3.4 and~4.3--4.4]{ch10:HanLin2011}. Differentiation is therefore classical at this stage. Writing $a^{ij}(x)=\partial_{p_j}A^i(Du(x))$, the function $v$ satisfies the uniformly elliptic nondivergence-form equation
\begin{equation}
\sum_{i,j=1}^{n}a^{ij}D_{ij}v+\sum_{i,j=1}^{n}(D_i a^{ij})D_jv=0.
\end{equation}
The Schauder estimate~\cite[Section~5.4]{ch10:HanLin2011}, applied on $B_{3/2}$ with the uniform coefficient bounds for $\eps\le1$, now yields
\begin{equation}
\label{ch10:equation:schauder}
\sup_{B_1}|Dv|\le C(n)\|v\|_{L^\infty(B_{3/2})}.
\end{equation}
Since $v=D_k u$, the assumed bound $|Du|\le\eps$ directly yields $\|v\|_{L^\infty(B_{3/2})}\le\eps$; hence
\begin{equation}
\label{ch10:equation:second-derivative-final}
\sup_{B_1}|D^{2}u|\le C(n)\,\eps,
\end{equation}
which is~\eqref{ch10:equation:second-derivative}.
\end{proof}
\begin{lemma}
\label{ch10:lemma:int-gradient}
Let $u$ solve the minimal surface equation on $B_2^{n}$ and suppose $|Du|\le\eta_0$. Then
\begin{equation}
\label{ch10:equation:int-gradient}
\sup_{B_1}|Du|\le C(n,\eta_0)\big(\fint_{B_2}|u-u_0|^{2}\big)^{1/2}.
\end{equation}
\end{lemma}
\begin{proof}
Let $u_0=\fint_{B_2}u\,d\cL^{n}$. The Caccioppoli inequality (Lemma~\ref{ch10:lemma:caccioppoli}) applied to $u-u_0$ with a cutoff $\eta$ supported in $B_2$ and equal to $1$ on $B_1$ yields
\begin{equation}
\label{ch10:equation:int-gradient-caccioppoli}
\int_{B_1}|Du|^{2}\,d\cL^{n}\le C(n,\eta_0)\int_{B_2}|D\eta|^{2}|u-u_0|^{2}\,d\cL^{n}.
\end{equation}
Since $|D\eta|\le C$, the right-hand side is bounded by
\begin{equation}
\label{ch10:equation:int-gradient-rhs}
C(n,\eta_0)\int_{B_2}|u-u_0|^{2}\,d\cL^{n}.
\end{equation}
Differentiating the equation yields uniformly elliptic equations for the first derivatives. The De Giorgi step yields H\"older coefficients, after which Schauder estimates and bootstrap yield every higher derivative bound. In particular, the interior Moser--Schauder theory upgrades the integral estimate to a supremum estimate on $B_1$~\cite[Chapters~3--5]{ch10:HanLin2011}, with constants depending on $n$ and $\eta_0$.
\begin{equation}
\label{ch10:equation:int-gradient-harnack}
\sup_{B_1}|Du|^{2}\le C(n,\eta_0)\fint_{B_2}|Du|^{2}\,d\cL^{n}.
\end{equation}
Combining~\eqref{ch10:equation:int-gradient-caccioppoli} and~\eqref{ch10:equation:int-gradient-harnack},
\begin{equation}
\label{ch10:equation:int-gradient-final}
\sup_{B_1}|Du|^{2}\le C(n,\eta_0)\fint_{B_2}|u-u_0|^{2}\,d\cL^{n}.
\end{equation}
Taking square roots yields~\eqref{ch10:equation:int-gradient}.
\end{proof}
\begin{lemma}
\label{ch10:lemma:mse-interior}
If $u$ solves the minimal surface equation on $B_2$ and $|Du|\le\eta$, then for every $k\ge1$,
\begin{equation*}
\sup_{B_1}|D^ku|
\le C(n,\eta,k)\left(\fint_{B_2}|u-u_{B_2}|^2\right)^{1/2}.
\end{equation*}
\end{lemma}
\begin{proof}
Lemma~\ref{ch10:lemma:caccioppoli} controls the Dirichlet energy by the oscillation. Differentiating the equation yields uniformly elliptic equations for the first derivatives. The De Giorgi step yields H\"older coefficients, after which Schauder estimates and bootstrap yield every higher derivative bound. Fixing $\eta$ makes the constants independent of the particular graph~\cite[Chapters~3--5]{ch10:HanLin2011}.
\end{proof}

\subsubsection{Explicit logarithmic double-layer approximations}
\label{ch10:subsection:logarithmic-double-layer}
Concrete radial profiles make the capacity estimate quantitative for an $\cH^{n-2}$-finite singular set. The construction uses a fixed outer cover and a separate small parameter in each transition layer.

\paragraph{Multiscale annular cutoffs in dimension $n\ge3$}
\label{ch10:subsubsection:annular-cutoffs}
Let $\Gamma\Subset B_r$ be compact with $\cH^{n-2}(\Gamma)<\infty$. Choose finitely many balls $B_{a_i}(x_i)$ and a finite number $S$ such that
\begin{equation}
\label{ch10:equation:log-cover}
\Gamma\subset\bigcup_{i=1}^N B_{a_i/2}(x_i),\qquad
0<a_i<1/2,\qquad
\sum_{i=1}^N a_i^{n-2}\le S<\infty.
\end{equation}
For $0<\varepsilon<1$, put
\begin{equation}
\label{ch10:equation:log-cutoff-one}
\chi_{\varepsilon,i}(x)=
\begin{cases}
0, & |x-x_i|\le\varepsilon a_i,\\[3pt]
\dfrac{\log(|x-x_i|/(\varepsilon a_i))}{\log(1/\varepsilon)},
&\varepsilon a_i<|x-x_i|<a_i,\\[7pt]
1, & |x-x_i|\ge a_i.
\end{cases}
\end{equation}
The endpoint values agree; hence $\chi_{\varepsilon,i}$ is Lipschitz. In the transition annulus,
\begin{equation}
\label{ch10:equation:log-gradient-one}
D\chi_{\varepsilon,i}(x)
=\frac{x-x_i}{|x-x_i|^2\log(1/\varepsilon)},
\qquad |D\chi_{\varepsilon,i}(x)|
=\frac1{|x-x_i|\log(1/\varepsilon)}.
\end{equation}
Polar coordinates therefore yield
\begin{equation}
\label{ch10:equation:log-energy-one}
\begin{aligned}
\int_{\bR^n}|D\chi_{\varepsilon,i}|^2\,dx
&=\frac{n\omega_n}{(\log(1/\varepsilon))^2}
\int_{\varepsilon a_i}^{a_i}\rho^{n-3}\,d\rho\\
&=\frac{n\omega_n a_i^{n-2}(1-\varepsilon^{n-2})}
{(n-2)(\log(1/\varepsilon))^2}.
\end{aligned}
\end{equation}
The important feature is the denominator: the finite covering sum need not tend to zero.

Set $\chi_{\mathcal C,\varepsilon}=\min_i\chi_{\varepsilon,i}$. A finite minimum of Lipschitz functions is Lipschitz, and at almost every point its gradient agrees with that of one active function. Hence
\begin{equation}
\label{ch10:equation:minimum-energy-estimate}
\int|D\chi_{\mathcal C,\varepsilon}|^2\,dx
\le\sum_{i=1}^N\int|D\chi_{\varepsilon,i}|^2\,dx
\le\frac{n\omega_n S}{(n-2)(\log(1/\varepsilon))^2}.
\end{equation}
Furthermore, the function $\chi_{\mathcal C,\varepsilon}$ satisfies $\chi_{\mathcal C,\varepsilon}=0$ on the inner balls covering $\Gamma$ and $\chi_{\mathcal C,\varepsilon}=1$ outside $\bigcup_iB_{a_i}(x_i)$. Refining the outer cover at subsequent steps ensures pointwise convergence to one outside $\Gamma$; compactness of $\Gamma$ yields a positive distance at each such point.

\paragraph{The two-dimensional logarithmic--logarithmic profile}
\label{ch10:subsubsection:loglog-cutoffs}
For $n=2$, finite $\cH^0(\Gamma)$ means that $\Gamma$ is a finite set.

Fix one of its points and an outer radius $a<e^{-2}$, and write
\begin{equation}
\label{ch10:equation:loglog-parameters}
a_0=\log(1/a),\qquad
b_\varepsilon=\log(1/(\varepsilon a)),\qquad
D_\varepsilon=\log(b_\varepsilon/a_0).
\end{equation}
Define
\begin{equation}
\label{ch10:equation:loglog-cutoff-one}
\chi_\varepsilon(\rho)=
\begin{cases}
0,&0\le\rho\le\varepsilon a,\\[3pt]
\dfrac{\log\log(1/(\varepsilon a))-\log\log(1/\rho)}
{D_\varepsilon},&\varepsilon a<\rho<a,\\[7pt]
1,&\rho\ge a.
\end{cases}
\end{equation}
At $\rho=\varepsilon a$ the value is zero, and at $\rho=a$ it is one. In the annulus,
\begin{equation}
\label{ch10:equation:loglog-gradient-one}
\chi_\varepsilon'(\rho)=\frac1{D_\varepsilon\,\rho\log(1/\rho)}.
\end{equation}
Consequently,
\begin{equation}
\label{ch10:equation:loglog-energy-one}
\begin{aligned}
\int_{B_a\setminus B_{\varepsilon a}}|D\chi_\varepsilon|^2\,dx
&=\frac{2\pi}{D_\varepsilon^2}
\int_{\varepsilon a}^{a}\frac{d\rho}{\rho(\log(1/\rho))^2}\\
&=\frac{2\pi}{D_\varepsilon^2}
\left(\frac1{a_0}-\frac1{b_\varepsilon}\right).
\end{aligned}
\end{equation}
Since $b_\varepsilon\to\infty$ and $D_\varepsilon\sim\log\log(1/\varepsilon)$, the energy has order $(\log\log(1/\varepsilon))^{-1}$ and therefore tends to zero. Taking the minimum over the finitely many points of $\Gamma$ preserves the zero neighbourhood and yields a total energy bounded by the sum of these quantities.

For a general set of zero $2$-capacity, the defining approximation~\eqref{ch10:equation:capacity-inner-input} is used directly. The explicit profiles establish the finite-measure sufficient condition within this general capacity framework.

\paragraph{Exterior patching and preservation of the trace}
\label{ch10:subsubsection:separated-exterior-cutoff}
The outer cover can be chosen inside a ball $B_a$ with $\Gamma\subset B_a\Subset B_r$. Let $\chi^{\mathrm{out}}$ satisfy~\eqref{ch10:equation:exterior-patch}, and combine it with the inner sequence by~\eqref{ch10:equation:double-layer-combination}. On $B_a$ the exterior patch vanishes; hence only the capacity term changes. Near $\partial B_r$ the combined cutoff equals one, where the original zero trace of $W$ is already available.

For $W_k=\chi_kW$, the error splits as
\begin{equation}
\label{ch10:equation:double-layer-error-explicit}
\begin{aligned}
\|(\chi_k-1)DW\|_2
&\le\|(\chi_k^\Gamma-1)(1-\chi^{\mathrm{out}})DW\|_2,\\
\|WD\chi_k\|_2
&\le\|W\|_\infty\bigl(\|D\chi_k^\Gamma\|_2
+\|(1-\chi_k^\Gamma)D\chi^{\mathrm{out}}\|_2\bigr).
\end{aligned}
\end{equation}
Both lines tend to zero. This separates the inner energy~\eqref{ch10:equation:minimum-energy-estimate} from the fixed exterior profile and proves $W_k\to W$ strongly in $W^{1,2}_0(B_r)$.

\paragraph{Weak-form error decomposition}
\label{ch10:subsubsection:weak-form-error}
Let $F\in L^2(B_r;\bR^Q)$. The cutoff identities yield
\begin{equation}
\label{ch10:equation:weak-error-separated}
\begin{aligned}
J_k-J
&:=\int_{B_r}F\cdot D(\chi_kW)-\int_{B_r}F\cdot DW\\
&=\int_{B_r}(\chi_k-1)F\cdot DW
+\int_{B_r}WF\cdot D\chi_k,
\end{aligned}
\end{equation}
and therefore
\begin{equation}
\label{ch10:equation:weak-error-separated-bound}
|J_k-J|
\le\|(\chi_k-1)F\|_2\|DW\|_2
+\|W\|_\infty\|F\|_2\|D\chi_k\|_2.
\end{equation}
Both terms tend to zero.

For a stationary scalar graph, take $F_\alpha=A(Du_\alpha)$ with $A(p)=p(1+|p|^2)^{-1/2}$ and $W=U-V$. The harmonic extension satisfies $\int DV\cdot DW=0$ because $W$ has zero trace. Subtraction of the harmonic identity from the ordered flux identity yields
\begin{equation}
\label{ch10:equation:global-defect-identity}
\int_{B_r}|DW|^2\,dx+\mathcal I(U,V)
=-\sum_{\alpha=1}^Q\int_{B_r}
\bigl(A(Du_\alpha)-Du_\alpha\bigr)\cdot DW_\alpha\,dx,
\qquad \mathcal I(U,V)\ge0.
\end{equation}
This is the identity to which the nonlinear estimate applies.

\paragraph{Dilation and multiple reference planes}
\label{ch10:subsubsection:approximation-scaling}
For $n\ge3$, dilation by $\lambda$ preserves the profile with the same $\varepsilon$:
\begin{equation}
\chi_{\varepsilon,i}^{(\lambda)}(\lambda x)=\chi_{\varepsilon,i}(x).
\end{equation}
Its energy scales by $\lambda^{n-2}$, in agreement with~\eqref{ch10:equation:log-energy-one}. The two-dimensional profile is evaluated afresh in the rescaled coordinates because its logarithmic parameters are not scale invariant.

For each reference plane $P_i$, construct the approximation on $B_r(0;P_i)$ independently and pass to the limit before summing. The resulting identity is
\begin{equation}
\sum_i\sum_{\alpha=1}^{Q_i}\int_{B_r(0;P_i)}
A(Du_{i,\alpha})\cdot DW_{i,\alpha}\,dx
=\sum_i\mathcal I(U_i,V_i)\ge0.
\end{equation}
Each projected branch set satisfies its own capacity hypothesis, and the final finite sum is formed after all componentwise limits.

\subsubsection{Ordered Dirichlet stability and its boundary formulation}
\label{ch10:subsection:ordered-dirichlet-stability}
The ordered scalar extension is determined entirely by its boundary data. Energy and trace estimates make this dependence explicit and permit passage from sheeting approximations to their harmonic replacements while preserving order and Dirichlet orthogonality.

\paragraph{Variational energy stability}
Let $g=(g_1,\dots,g_Q)$ and $h=(h_1,\dots,h_Q)$ be two ordered boundary selections on $\partial B_r$, and let $V$ and $W$ be their respective harmonic extensions. Then $Z=V-W$ is the harmonic extension of $g-h$. The Dirichlet principle and the trace-extension inequality yield
\begin{equation}
\label{ch10:equation:ordered-boundary-stability}
\int_{B_r}|DZ|^2\,dx
\le C(n,r)\|g-h\|_{H^{1/2}(\partial B_r;\bR^Q)}^2.
\end{equation}
The constant depends on the radius and the domain dimension, but not on the particular boundary selections. The estimate is formulated entirely in terms of the $H^{1/2}$ boundary trace. It is the energy analogue of the maximum-principle bound
\begin{equation}
\sup_{B_r}|V_\alpha-W_\alpha|
\le\sup_{\partial B_r}|g_\alpha-h_\alpha|.
\end{equation}
Consequently, boundary convergence in $H^{1/2}$ implies convergence in $W^{1,2}$, while boundary convergence in the supremum norm yields the boundedness required by the capacity approximation.

The order is also stable. If $g_\alpha\le g_{\alpha+1}$ and $h_\alpha\le h_{\alpha+1}$ on $\partial B_r$, then both $V$ and $W$ are ordered. Their difference ranges over the full vector space $\bR^Q$, rather than the ordered cone $K_Q$. The weak identity holds for every $\varphi\in W^{1,2}_0(B_r;\bR^Q)$, including $\varphi=V-W$.

If $V_j$ and $V$ are obtained from $g_j$ and $g$, respectively, and if $g_j\to g$ in $H^{1/2}(\partial B_r;\bR^Q)$, then
\begin{equation}
V_j\longrightarrow V\quad\text{in }W^{1,2}(B_r;\bR^Q).
\end{equation}
In particular,
\begin{equation}
\int_{B_r}DV_j\cdot D\varphi
\longrightarrow\int_{B_r}DV\cdot D\varphi
\end{equation}
for every fixed $\varphi\in W^{1,2}_0(B_r;\bR^Q)$. Thus the Dirichlet orthogonality is preserved under boundary perturbation.

\paragraph{Strict convexity in the ordered cone}
Uniqueness follows from strict convexity on the admissible ordered set
\begin{equation}
\mathcal C_g
=\{U\in W^{1,2}(B_r;\bR^Q):U(x)\in K_Q\text{ a.e.},\ U|_{\partial B_r}=g\}.
\end{equation}
Here the ordered cone is
\begin{equation*}
K_Q=\{z\in\bR^Q:z_1\le\cdots\le z_Q\}.
\end{equation*}
For $V,W\in\mathcal C_g$ and $t\in[0,1]$, we have $(1-t)V+tW\in\mathcal C_g$. Define
\begin{equation}
\mathcal E(U)=\sum_{\alpha=1}^Q\int_{B_r}|DU_\alpha|^2\,dx.
\end{equation}
Then
\begin{equation}
\mathcal E((1-t)V+tW)
=(1-t)\mathcal E(V)+t\mathcal E(W)
-t(1-t)\int_{B_r}|D(V-W)|^2\,dx.
\end{equation}
If $V$ and $W$ are both minimizers, the left-hand side is at least $(1-t)\mathcal E(V)+t\mathcal E(W)$; hence
\begin{equation}
t(1-t)\int_{B_r}|D(V-W)|^2\,dx=0.
\end{equation}
Taking $t=1/2$ yields $D(V-W)=0$ almost everywhere. Since $V-W$ has zero trace, we obtain $V=W$. This proves uniqueness directly from strict convexity and zero trace, even when the ordered selection is nonsmooth at coincidence points.

The same calculation shows why vector-valued generalizations cannot be asserted from the scalar proof. The ordered cone $K_Q$ is convex in $\bR^Q$, but the corresponding constraint on each coordinate of a vector target would couple the labels in a different way. The example for $\mathcal A_2(\bR^2)$ recorded in~\cite{ch10:Hirsch2016} shows that fixed boundary data need not determine a unique vector-valued minimizer.

\paragraph{The quadratic example in full coordinates}
Let $Q=2$ and take boundary data $g_1=-g_2$ on $\partial B_1$ with $g_1\le g_2$. Since $g_2=-g_1$, the two harmonic extensions satisfy $v_2=-v_1$. Ordering yields $v_1\le v_2$, and hence $v_1\le0\le v_2=-v_1$ throughout $B_1$. The energy decomposes as
\begin{equation}
\mathcal E(v_1,v_2)=2\int_{B_1}|Dv_1|^2\,dx.
\end{equation}
If $W=(w_1,w_2)$ is any ordered extension with the same boundary data, the scalar Dirichlet principle yields
\begin{equation}
\int_{B_1}|Dv_1|^2\le\int_{B_1}|Dw_1|^2,
\qquad
\int_{B_1}|Dv_2|^2\le\int_{B_1}|Dw_2|^2.
\end{equation}
Summing these inequalities proves global minimality. If equality holds, then each must be an equality, and the scalar uniqueness argument yields $w_1=v_1$ and $w_2=v_2$.

For an explicit ordered example, let $g_1(x)=-x_1$ and $g_2(x)=x_1$ on $\partial B_1$. Then $g_1\le g_2$, and the harmonic extensions $v_1(x)=-x_1$ and $v_2(x)=x_1$ satisfy $v_1\le v_2$. Their difference belongs to the unconstrained vector test space, even when the difference of two ordered selections is not itself ordered.

The example also clarifies the role of zero trace. If $U$ and $V$ have the same boundary values, then $W=U-V$ vanishes on $\partial B_1$; hence the harmonic orthogonality yields
\begin{equation}
\int_{B_1}DV\cdot DW\,dx=0.
\end{equation}
Expanding $U=V+W$ yields
\begin{equation}
\int_{B_1}|DU|^2
=\int_{B_1}|DV|^2+\int_{B_1}|DW|^2
+2\int_{B_1}DV\cdot DW
=\int_{B_1}|DV|^2+\int_{B_1}|DW|^2.
\end{equation}
This identity is independent of any smooth labeling at the branch set and is used in the energy capture estimate below.

\paragraph{Boundary values on spheres and traces of ordered selections}
For a Lipschitz $Q$-valued function $u$ on $B_r$, the ordered boundary selection is obtained by restricting the globally ordered components to $\partial B_r$. Since each ordered component is Lipschitz, its trace is continuous and
\begin{equation}
g_1\le g_2\le\cdots\le g_Q
\qquad\text{on }\partial B_r.
\end{equation}
The scalar harmonic extension $v_\alpha$ therefore has the same order. The harmonic maximum principle yields
\begin{equation}
\min_{\partial B_r}g_\alpha\le v_\alpha\le\max_{\partial B_r}g_\alpha
\end{equation}
for every $\alpha$, and hence
\begin{equation}
\|V\|_{L^\infty(B_r)}\le\|g\|_{L^\infty(\partial B_r)}.
\end{equation}
Combining this with the Lipschitz bound for $U$ shows that $W=U-V$ is bounded. Thus $W$ satisfies the boundedness hypothesis of the double-layer approximation.

For each radius $r$, the ordered trace and the ordered harmonic extension commute:
\begin{equation}
\bigl(u_{(\alpha)}\bigr|_{\partial B_r}
=\bigl(u|_{\partial B_r}\bigr)_{(\alpha)}.
\end{equation}
This elementary compatibility is important when a sequence of radii is used. It keeps the variational problem fixed across scales. The capacity approximation likewise fixes the ordered trace before constructing the double-layer approximation and taking the limit.

The preceding estimates establish all properties of the ordered harmonic extension required by the main estimate: ordering, uniqueness, boundedness, boundary stability, and Dirichlet orthogonality. The next step is to estimate the nonlinear defect and its expansion in powers of the slope.

\subsubsection{Boundary-energy scaling for ordered replacements}
\label{ch10:subsection:boundary-energy-scaling}
The trace and energy estimates have explicit radial forms. These forms make the constants in the ordered replacement compatible with the rescaling of the original minimal graph.

\paragraph{Harmonic extensions at radius $r$}
Let $g$ be an ordered trace on $\partial B_r$ and let $V$ be its harmonic extension. Define
\begin{equation}
g^{(r)}(\omega)=g(r\omega),\qquad
V^{(r)}(y)=V(ry),\qquad \omega\in S^{n-1},\quad y\in B_1.
\end{equation}
Then $V^{(r)}$ is the harmonic extension of $g^{(r)}$ on $B_1$. Since $DV^{(r)}(y)=rDV(ry)$, substitution yields
\begin{equation}
\label{ch10:equation:harmonic-energy-radius}
\int_{B_r}|DV(x)|^2\,dx
=r^{n-2}\int_{B_1}|DV^{(r)}(y)|^2\,dy.
\end{equation}
The scalar maximum principle yields the companion bound
\begin{equation}
\|V^{(r)}\|_{L^\infty(B_1)}
=\|V\|_{L^\infty(B_r)}
\le\|g\|_{L^\infty(\partial B_r)}
=\|g^{(r)}\|_{L^\infty(S^{n-1})}.
\end{equation}
Consequently, the difference $W=U-V$ is bounded by a quantity determined by the graph height and its trace.

If two ordered traces $g,h$ are compared, then $V-W$ is the harmonic extension of $g-h$. Applying~\eqref{ch10:equation:harmonic-energy-radius} to this difference yields
\begin{equation}
\int_{B_r}|D(V-W)|^2
=r^{n-2}\int_{B_1}|D(V^{(r)}-W^{(r)})|^2.
\end{equation}
Thus the energy stability estimate is governed by the same geometric scaling as the Dirichlet energy of the graph.

\paragraph{The scaled $H^{1/2}$ seminorm}
On $S^{n-1}$, use the Gagliardo seminorm
\begin{equation}
[f]_{H^{1/2}(S^{n-1})}^2
=\iint_{S^{n-1}\times S^{n-1}}
\frac{|f(\omega)-f(\eta)|^2}{|\omega-\eta|^n}
\,d\sigma(\omega)d\sigma(\eta).
\end{equation}
On $\partial B_r$, the corresponding seminorm is
\begin{equation}
[g]_{H^{1/2}(\partial B_r)}^2
=\iint_{\partial B_r\times\partial B_r}
\frac{|g(x)-g(y)|^2}{|x-y|^n}
\,d\sigma(x)d\sigma(y).
\end{equation}
Substituting $x=r\omega$ and $y=r\eta$, we obtain
\begin{equation}
\label{ch10:equation:trace-seminorm-scaling}
[g]_{H^{1/2}(\partial B_r)}^2
=r^{n-2}[g^{(r)}]_{H^{1/2}(S^{n-1})}^2.
\end{equation}
The full $H^{1/2}$ norm also includes the $L^2$ term, which scales as
\begin{equation}
\|g\|_{L^2(\partial B_r)}^2
=r^{n-1}\|g^{(r)}\|_{L^2(S^{n-1})}^2.
\end{equation}
These formulas make the radius dependence in the energy and trace estimates explicit and keep the constants independent of the particular graph.

\paragraph{Boundary-energy stability at radius $r$}
For a harmonic difference $Z=V-W$, the Dirichlet principle and the trace-extension inequality on $B_1$ yield
\begin{equation}
\int_{B_1}|DZ^{(r)}|^2
\le C(n)[g^{(r)}-h^{(r)}]_{H^{1/2}(S^{n-1})}^2.
\end{equation}
Scaling the harmonic difference in~\eqref{ch10:equation:harmonic-energy-radius} gives
\begin{equation}
\int_{B_r}|DZ|^2\,dx
\le C(n)r^{n-2}[g^{(r)}-h^{(r)}]_{H^{1/2}(S^{n-1})}^2,
\end{equation}
which is the same estimate as before the scaling.

\paragraph{Height-normalized boundary data}
For a graph height normalized by $u_s(x)=s^{-1}u(sx)$, the boundary data are $g_s(\omega)=s^{-1}g(s\omega)$. The harmonic extension is $V_s(y)=s^{-1}V(sy)$, and
\begin{equation}
DV_s(y)=DV(sy),\qquad
\|V_s\|_\infty=s^{-1}\|V\|_\infty.
\end{equation}
Thus
\begin{equation}
\int_{B_{r/s}}|DV_s|^2
=s^{-n}\int_{B_r}|DV|^2.
\end{equation}
The ordered difference $W_s=U_s-V_s$ satisfies the same identity. Combining this with the sixth-power scaling yields
\begin{equation}
\frac{\int_{B_{r/s}}|DW_s|^2}{\int_{B_{r/s}}|DU_s|^6}
=\frac{\int_{B_r}|DW|^2}{\int_{B_r}|DU|^6}
\le\frac14.
\end{equation}
The absorption estimate is therefore independent of the choice of radius and of the height normalization. When the denominator vanishes, the corresponding gradient energy is zero and the estimate is trivial.

\paragraph{Convergence on a fixed sphere}
If $g_j\to g$ in $H^{1/2}(\partial B_r)$, then the scaled data satisfy $g_j^{(r)}\to g^{(r)}$ in $H^{1/2}(S^{n-1})$. The unit-ball harmonic-extension estimate yields
\begin{equation}
V_j^{(r)}\longrightarrow V^{(r)}
\quad\text{in }W^{1,2}(B_1).
\end{equation}
Undoing the scaling proves $V_j\to V$ in $W^{1,2}(B_r)$. For every fixed $\varphi\in W^{1,2}_0(B_r)$,
\begin{equation}
\int_{B_r}DV_j\cdot D\varphi
\longrightarrow\int_{B_r}DV\cdot D\varphi.
\end{equation}
If $U_j\to U$ in $W^{1,2}(B_r)$, then $W_j=U_j-V_j$ converges strongly to $W=U-V$, and the identity $\int DV\cdot DW=0$ follows from the corresponding identities at every finite stage.

\subsubsection{Weak formulation on the regular sheets and crossing interfaces}
\label{ch10:subsection:trace-quotients}
Regular-sheet equations become a global ordered flux inequality after a finite local test construction and a capacity limit. The branch set and the coincidence set are distinct: smooth sheets may cross transversally, and such crossings are regular in the immersed convention but generally have nonzero $2$-capacity. The minimal-graph flux has a favourable monotonicity at these interfaces.

\paragraph{Local tests on the regular domain}
Let $U=(u_1,\dots,u_Q)$ be the ordered selection of a stationary scalar $Q$-valued graph and let $\Gamma$ be its projected branch set. Put $D=B_r\setminus\Gamma$. On every sufficiently small ball $D_j\Subset D$, the unordered graph decomposes into smooth single-valued minimal graphs. If $\varphi$ is a smooth compactly supported test in one such ball, stationarity of each smooth sheet gives
\begin{equation*}
\sum_{\alpha=1}^Q\int_{D_j}A(Du_\alpha)\cdot D\varphi_\alpha\,dx
=\sum_{\text{local sheets }s}\int_{D_j}A(Df_s)\cdot D\psi_s\,dx=0,
\qquad A(p)=\frac{p}{\sqrt{1+|p|^2}},
\end{equation*}
where $\psi_s$ is the test transported to the sheet $f_s$. This identity is used only away from crossing interfaces. At an interface the ordered labels on its two sides need not agree, so an additional boundary calculation is necessary.

\begin{lemma}
\label{ch10:lemma:ordered-flux-interface}
Let $U$ be the ordered selection of a stationary Lipschitz scalar $Q$-valued graph on $B_r$, and suppose that its projected branch set $\Gamma$ has zero $2$-capacity. Let $Z=(z_1,\dots,z_Q)\in W^{1,2}(B_r;\bR^Q)\cap L^\infty$ satisfy $z_1\le\cdots\le z_Q$ almost everywhere, and assume that $W=U-Z$ belongs to $W^{1,2}_0(B_r;\bR^Q)$. Then
\begin{equation}
\label{ch10:equation:ordered-flux-interface}
\mathcal I(U,Z):=\sum_{\alpha=1}^Q\int_{B_r}
A(Du_\alpha)\cdot D(u_\alpha-z_\alpha)\,dx\ge0.
\end{equation}
If there are no transverse crossings, then $\mathcal I(U,Z)=0$.
\end{lemma}
\begin{proof}
Assume first that $W$ is supported away from $\Gamma$. The sheets are real analytic on the regular domain. At a tangential contact,
\begin{equation*}
f_s=f_t,\qquad Df_s=Df_t\quad\Longrightarrow\quad F_s=F_t ,
\end{equation*}
and unique continuation makes the tangential-contact set codimension at least two~\cite[Lemma~4]{ch10:Sheetwise2026}; it is excised by the same capacity argument. The remaining transverse coincidence sets are locally finite real analytic hypersurfaces.

Let $\nu$ point from the $-$ side to the $+$ side, and let $\pi(s)$ be the $+$-label of sheet $s$. With $F_s=A(Df_s)\cdot\nu$ and $Z$ interpreted by traces, integration on the two sides gives the interface term
\begin{equation}
\label{ch10:equation:crossing-relabeling}
\sum_s F_s\bigl(z_{\pi(s)}-z_s\bigr).
\end{equation}
If sheets $s,t$ interchange, then
\begin{equation*}
f_s-f_t<0\ \text{on the $-$ side},\qquad f_s-f_t>0\ \text{on the $+$ side},
\qquad f_s=f_t\ \text{on the interface}.
\end{equation*}
Consequently,
\begin{equation*}
\partial_\nu(f_s-f_t)\ge0
\quad\xrightarrow{p\mapsto p(1+|p|^2)^{-1/2}\text{ strictly monotone}}\quad
F_s\ge F_t .
\end{equation*}
Since $Z$ is ordered, $\pi(s)>\pi(t)$ implies $z_{\pi(s)}\ge z_{\pi(t)}$. Every sorting exchange therefore satisfies
\begin{equation*}
(F_s-F_t)(z_{\pi(s)}-z_{\pi(t)})\ge0 .
\end{equation*}
Iterating these exchanges and applying the rearrangement inequality give
\begin{equation*}
\sum_s F_s z_{\pi(s)}\ge\sum_s F_s z_s
\quad\Longrightarrow\quad
\sum_s F_s(z_{\pi(s)}-z_s)\ge0 .
\end{equation*}
Finite summation over interfaces proves the assertion away from $\Gamma$; without relabelling, the interface term vanishes.

For the general case, replace $W$ by $\chi_kW$, with $\chi_k$ from Lemma~\ref{ch10:lemma:double-layer-capacity-approximation}. The factor $\chi_k$ preserves the nonnegative interface calculation. Put $F_\alpha=A(Du_\alpha)$ and define
\begin{equation*}
J_k=\sum_\alpha\int F_\alpha\cdot D(\chi_kW_\alpha),
\qquad
J=\sum_\alpha\int F_\alpha\cdot DW_\alpha .
\end{equation*}
The product rule and Lemma~\ref{ch10:lemma:double-layer-capacity-approximation} give
\begin{equation*}
|J_k-J|
\le\|(1-\chi_k)F\|_2\|DW\|_2
+\|W\|_\infty\|F\|_2\|D\chi_k\|_2
\longrightarrow0 .
\end{equation*}
Thus $J_k$ are nonnegative and converge to $\mathcal I(U,Z)=J\ge0$ in the original ball.
\end{proof}

\paragraph{The capacity limit in detail}
Let $V$ be the ordered harmonic extension and put $W=U-V$. The scalar maximum principle makes $V$ bounded, and hence $W$ is a bounded vector function in $W^{1,2}_0(B_r)$. Let $\chi_k$ be supplied by Lemma~\ref{ch10:lemma:double-layer-capacity-approximation}. If $w_m\in C_c^\infty(B_r)$ converge to $W$ in $W^{1,2}$, then $\chi_kw_m$ are compactly supported Lipschitz functions in $D$; mollification therefore approximates them by elements of $C_c^\infty(D)$. Moreover,
\begin{equation*}
D(\chi_kw_m)=\chi_kDw_m+w_mD\chi_k
\longrightarrow \chi_kDW+WD\chi_k
\qquad\text{in }L^2.
\end{equation*}
Thus $\chi_kW\in W^{1,2}_0(D)$, and the preceding interface computation applies to every $k$.

Let $F_\alpha=A(Du_\alpha)$. Since $|F_\alpha|\le1$, the vector $F$ belongs to $L^2$. The product rule yields
\begin{equation*}
J_k-\sum_\alpha\int F_\alpha\cdot DW_\alpha
=\sum_\alpha\int(\chi_k-1)F_\alpha\cdot DW_\alpha
+\sum_\alpha\int W_\alpha F_\alpha\cdot D\chi_k,
\end{equation*}
where $J_k=\sum_\alpha\int F_\alpha\cdot D(\chi_kW_\alpha)$. Cauchy--Schwarz gives
\begin{equation}
\label{ch10:equation:regular-capacity-limit}
|J_k-J|
\le\|(\chi_k-1)F\|_2\|DW\|_2
+\|W\|_\infty\|F\|_2\|D\chi_k\|_2,
\qquad J=\sum_\alpha\int F_\alpha\cdot DW_\alpha.
\end{equation}
Both terms tend to zero. Lemma~\ref{ch10:lemma:ordered-flux-interface} identifies $J=\mathcal I(U,V)\ge0$.

Each $v_\alpha$ is harmonic and $W_\alpha$ has zero trace. Thus $\sum_\alpha\int Dv_\alpha\cdot DW_\alpha=0$. Writing $E=\int|DW|^2$ and subtracting the harmonic identity yields the exact defect formula
\begin{equation}
\label{ch10:equation:global-defect-exact}
E+\mathcal I(U,V)
=-\sum_\alpha\int(A(Du_\alpha)-Du_\alpha)\cdot DW_\alpha,
\qquad \mathcal I(U,V)\ge0.
\end{equation}
Dropping the nonnegative interface term gives the inequality used in the nonlinear absorption argument. The ordered Sobolev components therefore suffice across both the branch set and transverse crossings.
\paragraph{Trace stability and replacement errors}
Let $g_j,g$ be ordered traces and let $V_j,V$ be their harmonic extensions. The harmonic-extension estimate yields
\begin{equation}
\|V_j-V\|_{W^{1,2}(B_r)}
\le C(r)\|g_j-g\|_{H^{1/2}(\partial B_r)}.
\end{equation}
In particular, if $g_j\to g$ in $H^{1/2}(\partial B_r;\bR^Q)$, then
\begin{equation}
\int DV_j\cdot D\varphi\longrightarrow\int DV\cdot D\varphi
\end{equation}
for every $\varphi\in W^{1,2}_0(B_r;\bR^Q)$. The maximum principle also yields
\begin{equation}
\|V_j-V\|_\infty\le\|g_j-g\|_{L^\infty(\partial B_r)}
\end{equation}
for bounded boundary data.

If $U_j\to U$ in $W^{1,2}(B_r)$ and $g_j\to g$ in $H^{1/2}(\partial B_r)$, then $W_j=U_j-V_j\to W$ in $W^{1,2}$. Harmonic orthogonality and the defect identity pass to the limit. If $U_j\to U$ in $C^1(\overline B_r)$, the right-hand side of the sixth-power estimate also converges; hence the estimate is inherited by the limit graph.

\paragraph{Normalization and multiple reference planes}
For scalar unordered tuples,
\begin{equation}
\mathcal G(U,\widetilde U)^2
=\frac1Q\sum_{\alpha=1}^Q|u_{(\alpha)}-\widetilde u_{(\alpha)}|^2.
\end{equation}
Thus the normalized Almgren energy and sixth-power integral each differ from their Euclidean ordered counterparts by $Q^{-1}$. The same factor appears on both sides of the replacement inequality, leaving its numerical constant unchanged.

On each reference plane $P_i$, the local test construction is performed with the graph $U_i$ and its own projected branch set. After taking the capacity limit on that plane, summation yields
\begin{equation}
\sum_i\sum_{\alpha=1}^{Q_i}\int
A(Du_{i,\alpha})\cdot DW_{i,\alpha}\,dx
=\sum_i\mathcal I(U_i,V_i)\ge0.
\end{equation}
The nonlinear estimate is then applied to each vector $W_i$ and summed over the finite index set. This preserves both the zero-trace conditions and the energy normalization.

\subsection{Nonlinear defects and scale selection}
\label{ch10:subsection:defect-scale-group}
With the weak identities in place, nonlinear remainders and geometric scale choices can be estimated independently.

\subsubsection{Nonlinear defect expansions and energy capture}
\label{ch10:subsection:nonlinear-defect-expansions}
The nonlinear remainder has a precise algebraic form. We first expand the minimal surface flux, then insert the expansion into the exact defect identity with its nonnegative ordered-interface term. The resulting estimates use only the slope bound and the ordered Sobolev structure.

\paragraph{Uniform expansion of the area flux}
Set $A(p)=p(1+|p|^2)^{-1/2}$. For $|p|<1$, the binomial series yields
\begin{equation}
(1+|p|^2)^{-1/2}
=1-\frac12|p|^2+\frac38|p|^4
-\frac5{16}|p|^6+O(|p|^8).
\end{equation}
Multiplication by $p$ yields
\begin{equation}
A(p)=p-\frac12|p|^2p+\frac38|p|^4p
-\frac5{16}|p|^6p+O(|p|^8p).
\end{equation}
For the sixth-power estimate we need only the first nonlinear term. A direct derivative bound yields the uniform estimate
\begin{equation}
|A(p)-p|
=|p|\left(1-(1+|p|^2)^{-1/2}\right)
\le\frac12|p|^3
\qquad(|p|\le1).
\end{equation}
Indeed, the function $f(s)=1-(1+s)^{-1/2}$ satisfies $f(0)=0$ and $f'(s)=\frac12(1+s)^{-3/2}\le\frac12$ for $s\ge0$; hence $f(s)\le s/2$. The constant is therefore independent of $n$ and of the particular graph.

\begin{lemma}
\label{ch10:lemma:slope-flux-absorption}
Define the exact flux weight
\begin{equation*}
\Phi(p)=1-(1+|p|^2)^{-1/2}.
\end{equation*}
Then $|A(p)-p|=\Phi(p)|p|$ and $0\le\Phi(p)\le|p|^2/2$ for every $p$; in particular, $0\le\Phi(p)\le1/2$ when $|p|\le1$. Moreover, suppose that $U,V\in W^{1,2}$ satisfy $W=U-V$, together with the defect identity
\begin{equation*}
E+\mathcal I=-\int(A(DU)-DU)\cdot DW,
\qquad E:=\int|DW|^2,\quad \mathcal I\ge0.
\end{equation*}
Then
\begin{equation*}
E\le\int\Phi(DU)^2|DU|^6.
\end{equation*}
If in addition $|DU|\le1$ almost everywhere, then the right-hand side is at most $\frac14\int|DU|^6$. The same uniform sixth-power bound also follows directly from $|A(p)-p|\le|p|^3/2$ without invoking a pointwise bound on $\Phi$. 
\end{lemma}
\begin{proof}
For $s\ge0$, rationalization yields
\begin{equation*}
\frac{1-(1+s)^{-1/2}}s
=\frac1{\sqrt{1+s}\,(1+\sqrt{1+s})}\le\frac12,
\end{equation*}
with the quotient at $s=0$ interpreted by continuity. Hence $|A(p)-p|=\Phi(p)|p|$. For every $\delta>0$, Young's inequality gives
\begin{equation*}
E\le\int\Phi(DU)|DU|^3|DW|
\le\delta E+\frac1{4\delta}\int\Phi(DU)^2|DU|^6.
\end{equation*}
Choosing $\delta=1/2$ and absorbing $E$, after discarding $\mathcal I\ge0$, proves the first inequality. Under $|DU|\le1$, the second follows from $0\le\Phi\le1/2$. The final sentence uses the direct pointwise bound $|A(p)-p|\le|p|^3/2$ and the same Young absorption.
\end{proof}

For a more precise error decomposition, define
\begin{equation}
R_3(p):=A(p)-p+\frac12|p|^2p.
\end{equation}
Then $R_3(p)=O(|p|^5)$, and for $|p|\le1$ we have
\begin{equation}
|R_3(p)|\le C|p|^5.
\end{equation}
The exact defect identity consequently becomes
\begin{equation}
\begin{aligned}
\int|DW|^2+\mathcal I(U,V)
&=-\int(A(Du)-Du)\cdot DW\\
&=\frac12\int|Du|^2Du\cdot DW
-\int R_3(Du)\cdot DW,
\qquad \mathcal I(U,V)\ge0
\end{aligned}
\end{equation}
The first term contains the cubic expression $|Du|^2Du$, while the second is controlled by $|Du|^5$. This is the exact starting point for the sixth-power and higher-order error estimates.

\paragraph{Absorption and the sixth-power estimate}
Applying Cauchy--Schwarz and the direct Young inequality $ab\le a^2+b^2/4$ to the full remainder yields
\begin{equation}
\begin{aligned}
\int|DW|^2
&\le\int|A(Du)-Du||DW|\\
&\le\frac12\int|Du|^3|DW|\\
&\le\frac12\int|DW|^2+\frac18\int|Du|^6.
\end{aligned}
\end{equation}
Absorbing the common term yields
\begin{equation}
\int|DW|^2\le\frac14\int|Du|^6.
\end{equation}
For the Euclidean norm on the ordered vector, absorption yields the numerical constant $1/4$; if the Almgren metric is normalized by $1/Q$, the same factor occurs on both sides. For multiple reference planes, the same computation is performed on each component and then summed:
\begin{equation}
\sum_i\int_{B_r(0;P_i)}|DW_i|^2
\le\frac14\sum_i\int_{B_r(0;P_i)}|Du_i|^6,
\qquad Q=\sum_iQ_i.
\end{equation}
The constant is independent of the radius because the absorption and the pointwise flux estimate are independent of scale.

The fifth-order remainder can be treated in the same way:
\begin{equation}
\left|\int R_3(Du)\cdot DW\right|
\le C\int|Du|^5|DW|
\le\frac14\int|DW|^2+C'\int|Du|^{10}.
\end{equation}
After absorbing $\frac14\int|DW|^2$, we obtain
\begin{equation}
\int|DW|^2
\le C\int|Du|^6+C'\int|Du|^{10}.
\end{equation}
Together with the sixth-power estimate, this refinement displays the leading cubic defect and the next nonlinear order explicitly.

\paragraph{Energy orthogonality and relative error}
Since $W=U-V$ has zero trace, we have $\int DV\cdot DW=0$. Therefore
\begin{equation}
\int|DU|^2=\int|DV|^2+\int|DW|^2.
\end{equation}
If $|Du|\le\eta\le1$ on every sheet, then
\begin{equation}
\int|Du|^6\le\eta^4\int|Du|^2.
\end{equation}
The sixth-power estimate implies
\begin{equation}
0\le\int|DU|^2-\int|DV|^2
=\int|DW|^2
\le C\eta^4\int|DU|^2.
\end{equation}
Thus the harmonic replacement captures the Dirichlet energy up to the relative error $O(\eta^4)$. This relative form is the content used in the excess-decay argument: the leading Dirichlet energy of $V$ is the same as that of $U$, up to a small multiple of the slope raised to the fourth power.

The error also has an $L^2$ form. Zero-trace Poincar\'e yields
\begin{equation}
\int_{B_r}|W|^2
\le C(n)r^2\int_{B_r}|DW|^2
\le C(n,Q)r^2\int_{B_r}|Du|^6.
\end{equation}
Dividing by $r^{n+2}$ yields
\begin{equation}
r^{-n-2}\int_{B_r}|W|^2
\le C(n,Q)r^{-n}\int_{B_r}|Du|^6.
\end{equation}
The left-hand side is the scale-invariant height excess, and the right-hand side is controlled by the sixth power of the slope.

\paragraph{Scaling verification}
Fix $s>0$ and define $u_s(x)=s^{-1}u(sx)$, together with $v_s(x)=s^{-1}v(sx)$ and $W_s=u_s-v_s$. Then $DW_s(x)=DW(sx)$; hence
\begin{equation}
\int_{B_{r/s}}|DW_s|^2
=s^{-n}\int_{B_r}|DW|^2.
\end{equation}
Similarly,
\begin{equation}
\int_{B_{r/s}}|Du_s|^6
=s^{-n}\int_{B_r}|Du|^6.
\end{equation}
The sixth-power estimate is therefore scale invariant. Since $Du_s(x)=Du(sx)$, the relative slope $\eta$ and the $O(\eta^4)$ factor are independent of the chosen radius.

The same change of variables yields
\begin{equation}
(r/s)^{-n-2}\int_{B_{r/s}}|W_s|^2
=r^{-n-2}\int_{B_r}|W|^2.
\end{equation}
Thus the height excess and the energy error use the same normalization at every scale. For multiple reference planes, applying this on each $B_r(0;P_i)$ and summing preserves the total multiplicity $Q=\sum_iQ_i$.

\paragraph{A direct quadratic check}
Take $u_\varepsilon(x)=\varepsilon(|x|^2-1)$ on $B_1$, whose harmonic replacement with zero boundary data is $v=0$. Then $DW=Du_\varepsilon=2\varepsilon x$, and
\begin{equation}
\int_{B_1}|DW|^2
=4\varepsilon^2\int_{B_1}|x|^2\,dx
=\frac{4n\omega_n}{n+2}\varepsilon^2.
\end{equation}
The sixth-power integral is
\begin{equation}
\int_{B_1}|Du_\varepsilon|^6
=64\varepsilon^6\int_{B_1}|x|^6\,dx
=\frac{64n\omega_n}{n+6}\varepsilon^6.
\end{equation}
Their ratio is
\begin{equation}
\frac{\int|Du_\varepsilon|^6}{\int|Du_\varepsilon|^2}
=\frac{16(n+2)}{n+6}\varepsilon^4.
\end{equation}
The ratio has relative order $\varepsilon^4$, in agreement with the cubic flux remainder and Young absorption.

The corresponding energy identity is immediate:
\begin{equation}
\int|Du_\varepsilon|^2
=\int|Dv|^2+\int|DW|^2
=0+\frac{4n\omega_n}{n+2}\varepsilon^2,
\end{equation}
since $v=0$ and $W=u_\varepsilon$. This is consistent with the orthogonality decomposition used above.

\subsubsection{Spherical-harmonic decay of the ordered replacement}
\label{ch10:subsection:spherical-harmonic-decay}
The harmonic replacement has a stronger decay than the original graph at the linearized level. We derive it component by component, with the normalization of the ordered scalar target made explicit. This is the decay estimate that will be compared with the nonlinear defect in the main approximation.

\paragraph{Orthogonality on dyadic spheres}
Let $h$ be harmonic on $B_r$. On $\partial B_t$ with $0<t<r$, write the spherical-harmonic expansion
\begin{equation}
h(t\omega)=\sum_{k\ge0}t^k\varphi_k(\omega),
\end{equation}
where $\varphi_k$ is a spherical harmonic of degree $k$. The homogeneous harmonic polynomials $P_j(x)=|x|^j\varphi_j(x/|x|)$ and $P_k(x)=|x|^k\varphi_k(x/|x|)$ satisfy Green's second identity on $B_t$:
\begin{equation}
0=\int_{\partial B_t}
(P_j\partial_\nu P_k-P_k\partial_\nu P_j)\,d\sigma
=(j-k)t^{j+k-1}\int_{S^{n-1}}\varphi_j\varphi_k\,d\sigma.
\end{equation}
Hence
\begin{equation}
\int_{S^{n-1}}\varphi_j\varphi_k\,d\sigma=0
\qquad(j\ne k).
\end{equation}
The degree-zero mode is constant, and the degree-one mode is the restriction of an affine function. The sum of those two modes is therefore the best affine approximation to $h$ in $L^2$.

Put $P_0(x)=\varphi_0$ and $P_1(x)=|x|\varphi_1(x/|x|)$; their sum is affine. For $0<\theta<1$, orthogonality yields
\begin{equation}
\begin{aligned}
\int_{B_{\theta r}}|h-(P_0+P_1)|^2\,dx
&=\sum_{k\ge2}\frac{(\theta r)^{n+2k}}{n+2k}
\|\varphi_k\|_{L^2(S^{n-1})}^2\\
&\le\theta^{n+4}\sum_{k\ge2}\frac{r^{n+2k}}{n+2k}
\|\varphi_k\|_{L^2(S^{n-1})}^2.
\end{aligned}
\end{equation}
Since $P_0+P_1$ is affine, the right-hand side is bounded by the squared $L^2$ distance from $h$ to the space of affine functions on $B_r$. Therefore
\begin{equation}
\label{ch10:equation:harmonic-affine-decay}
\inf_{L'\text{ affine}}\int_{B_{\theta r}}|h-L'|^2\,dx
\le C(n)\theta^{n+4}
\inf_{L\text{ affine}}\int_{B_r}|h-L|^2\,dx.
\end{equation}
This linear decay follows from spherical-harmonic orthogonality and the radial mode estimates.

\paragraph{The ordered vector form}
Now let $V=(v_1,\dots,v_Q)$ be the ordered harmonic extension. Applying the preceding estimate to every $v_\alpha$ yields
\begin{equation}
\inf_{L'_\alpha\text{ affine}}\int_{B_{\theta r}}|v_\alpha-L'_\alpha|^2\,dx
\le C(n)\theta^{n+4}
\inf_{L_\alpha\text{ affine}}\int_{B_r}|v_\alpha-L_\alpha|^2\,dx.
\end{equation}
Summation over $\alpha$ yields
\begin{equation}
\sum_{\alpha=1}^Q\inf_{L'_\alpha}\int_{B_{\theta r}}|v_\alpha-L'_\alpha|^2\,dx
\le C(n)\theta^{n+4}
\sum_{\alpha=1}^Q\inf_{L_\alpha}\int_{B_r}|v_\alpha-L_\alpha|^2\,dx.
\end{equation}
The left-hand side is bounded below by the infimum over ordered vector-valued affine maps. Consequently,
\begin{equation}
\inf_{L'\in\mathcal A_Q^{\mathrm{aff}}}\int_{B_{\theta r}}|V-L'|^2\,dx
\le C(n)\theta^{n+4}
\inf_{L\in\mathcal A_Q^{\mathrm{aff}}}\int_{B_r}|V-L|^2\,dx,
\end{equation}
where $\mathcal A_Q^{\mathrm{aff}}$ denotes the class of $\bR^Q$-valued affine maps. The best affine error is computed in the Sobolev metric using the full class of vector-valued affine maps.

For a single $Q$-valued graph $u$, define
\begin{equation}
a_h(r):=r^{-n-2}
\inf_{L\in\mathcal A_Q^{\mathrm{aff}}}\int_{B_r}|h-L|^2\,dx.
\end{equation}
Then~\eqref{ch10:equation:harmonic-affine-decay} can be written
\begin{equation}
a_h(\theta r)\le C(n)\theta^2a_h(r).
\end{equation}
The exponent $2$ comes from dividing $\theta^{n+4}$ by $\theta^{n+2}$. This is the linear Campanato decay used below.

\paragraph{Transfer of the harmonic error to the graph}
For $0<s\le r$, set
\begin{equation}
\begin{aligned}
a_U(s)&=s^{-n-2}\inf_{L\text{ affine}}\int_{B_s}|U-L|^2,\\
a_V(s)&=s^{-n-2}\inf_{L\text{ affine}}\int_{B_s}|V-L|^2,\\
E_U(s)&=s^{-n}\int_{B_s}|DU|^6.
\end{aligned}
\end{equation}
Write $W=U-V$ and let $\bar W_{\theta r}=\fint_{B_{\theta r}}W\,dx$. Since $L'+\bar W_{\theta r}$ is affine whenever $L'$ is affine, the triangle inequality followed by minimization yields
\begin{equation}
\begin{aligned}
\inf_{L''\text{ affine}}\int_{B_{\theta r}}|U-L''|^2
&\le2\inf_{L'\text{ affine}}\int_{B_{\theta r}}|V-L'|^2
+2\int_{B_{\theta r}}|W-\bar W_{\theta r}|^2\\
&\le2\inf_{L'\text{ affine}}\int_{B_{\theta r}}|V-L'|^2
+C(n,Q)(\theta r)^2\int_{B_{\theta r}}|DW|^2,
\end{aligned}
\end{equation}
where the second line uses the mean-value Poincar\'e inequality of Lemma~\ref{ch10:lemma:poincare} on $B_{\theta r}$, rather than the zero-trace version. For $\rho=\theta r<r/2$, we choose $\eta\in C_c^1(B_{2\rho})$ with $0\le\eta\le1$ and $\eta=1$ on $B_\rho$, and $|D\eta|\le C/\rho$. Testing the graph and harmonic weak identities with $\eta^2W$ and subtracting yields the following identity. Its ordered-interface term is nonnegative: Lemma~\ref{ch10:lemma:ordered-flux-interface} applies with the ordered auxiliary map $(1-\eta^2)U+\eta^2V$, since $U-\bigl((1-\eta^2)U+\eta^2V\bigr)=\eta^2W$. 
\begin{equation}
\label{ch10:equation:localized-defect-identity}
\begin{aligned}
\int\eta^2|DW|^2+\mathcal I_\eta
={}&-\int\eta^2(A(DU)-DU)\cdot DW\\
&-2\int\eta(A(DU)-DU)W\cdot D\eta
-2\int\eta(DW\cdot D\eta)W,
\qquad \mathcal I_\eta\ge0
\end{aligned}
\end{equation}
Dropping $\mathcal I_\eta$ and using $|A(DU)-DU|\le|DU|^3/2$, Young's inequality yields
\begin{equation}
\label{ch10:equation:localized-defect-caccioppoli}
\int\eta^2|DW|^2
\le C\int\eta^2|DU|^6+C\int|D\eta|^2|W|^2.
\end{equation}
The outer-ball zero-trace Poincar\'e inequality and the sixth-power replacement estimate therefore yield
\begin{equation}
\label{ch10:equation:inner-energy-outer-control}
\begin{aligned}
\rho^2\int_{B_\rho}|DW|^2
&\le C\rho^2\int_{B_{2\rho}}|DU|^6
+C\int_{B_{2\rho}}|W|^2\\
&\le Cr^2\int_{B_r}|DU|^6
=Cr^{n+2}E_U(r).
\end{aligned}
\end{equation}
Combining this estimate with the mean-value Poincar\'e inequality above yields the unconditional two-scale formula
\begin{equation}
\label{ch10:equation:two-scale-outer-error}
a_U(\theta r)\le C(n)\theta^2a_V(r)+C(n,Q)\theta^{-n-2}E_U(r).
\end{equation}
If the replacement energy also satisfies the local bound
\begin{equation}
\label{ch10:equation:local-replacement-energy}
\int_{B_\rho}|DW|^2\le C\int_{B_\rho}|DU|^6,
\end{equation}
then the same mean-value argument instead yields
\begin{equation}
\label{ch10:equation:two-scale-inner-error}
a_U(\theta r)\le C(n)\theta^2a_V(r)+C(n,Q)\theta^{-n-2}E_U(\theta r).
\end{equation}
The small-slope bound $|Du|\le\eta_0$ also yields
\begin{equation}
(\theta r)^{-n}\int_{B_{\theta r}}|Du|^6
\le\eta_0^4(\theta r)^{-n}\int_{B_{\theta r}}|Du|^2,
\end{equation}
which separates the linear harmonic decay from the $O(\eta_0^4)$ nonlinear correction.

For multiple reference planes, the same argument is applied on each $B_r(0;P_i)$. The affine error remains on its own plane, and the final inequality is summed over $i$ with total multiplicity $Q=\sum_iQ_i$.

\paragraph{One-step transfer of the normalized height error}
The triangle inequality and zero-trace Poincar\'e yield
\begin{equation}
a_V(r)\le2a_U(r)+2r^{-n-2}\int_{B_r}|W|^2
\le2a_U(r)+CE_U(r).
\end{equation}
Substituting~\eqref{ch10:equation:two-scale-outer-error} into the outer-ball comparison, we obtain the self-contained one-step inequality
\begin{equation}
\label{ch10:equation:one-step-height-transfer}
a_U(\theta r)
\le C\theta^2a_U(r)
+C\bigl(\theta^2+\theta^{-n-2}\bigr)E_U(r).
\end{equation}
Here the same outer replacement $V$ is used in the affine decay and in the error estimate. The constant $\bar W_{\theta r}$ is absorbed into the affine competitor, while the zero-trace Poincar\'e estimate is applied only on the outer ball. Under the additional local replacement-energy hypothesis~\eqref{ch10:equation:local-replacement-energy},~\eqref{ch10:equation:two-scale-inner-error} instead yields
\begin{equation}
\label{ch10:equation:one-step-height-transfer-local}
a_U(\theta r)
\le C\theta^2a_U(r)
+C\theta^2E_U(r)+C\theta^{-n-2}E_U(\theta r).
\end{equation}

For multiple reference planes, define $a_U$ and $E_U$ as the corresponding sums over $i$. The same computation holds after summation because every term is nonnegative.

\paragraph{Mean-curvature forcing}
If the graph has nonzero scalar mean curvature $H$, the defect identity contains the same nonnegative ordered-interface term on the left and an additional term $\int W H\,dx$. H\"older's inequality yields
\begin{equation}
\left|\int_{B_s}WH\,dx\right|
\le\|W\|_2\|H\|_p|B_s|^{1/2-1/p}.
\end{equation}
Zero-trace Poincar\'e and Young's inequality produce
\begin{equation}
\left|\int_{B_s}WH\,dx\right|
\le\delta\int_{B_s}|DW|^2
+C_\delta s^2|B_s|^{1-2/p}\|H\|_{L^p(B_s)}^2.
\end{equation}
Since $|B_s|=\omega_ns^n$,
\begin{equation}
s^2|B_s|^{1-2/p}
=\omega_n^{1-2/p}s^{n+2\alpha},
\qquad \alpha=1-n/p.
\end{equation}
After absorbing $\delta\int|DW|^2$, the forcing contribution is therefore $C(n,p,\delta)s^{n+2\alpha}\|H\|_p^2$. The exponent is positive exactly when $p>n$.

\paragraph{A quadratic harmonic mode check}
A direct example verifies the exponent in the affine decay formula. On $B_\rho\subset\bR^n$, let
\begin{equation}
h(x)=x_1^2-x_2^2.
\end{equation}
It is harmonic and homogeneous of degree two. Its mean and its first moments vanish on every centered ball; hence its best affine approximation in $L^2(B_\rho)$ is zero.

In polar coordinates,
\begin{equation}
h(x)^2=r^4\cos^2(2\theta).
\end{equation}
The sphere moments are
\begin{equation}
\int_{S^{n-1}}x_1^4\,d\sigma=\frac{3\omega_n}{n+2},
\qquad
\int_{S^{n-1}}x_1^2x_2^2\,d\sigma=\frac{\omega_n}{n+2},
\end{equation}
and their difference yields $\int_{S^{n-1}}h^2\,d\sigma=4\omega_n/(n+2)$. Integrating the angular factor and then the radial factor yields
\begin{equation}
\int_{B_\rho}|h|^2\,dx
=\frac{4\omega_n\rho^{n+4}}{(n+2)(n+4)}.
\end{equation}
Consequently,
\begin{equation}
a_h(\rho):=\rho^{-n-2}\inf_{L\text{ affine}}\int_{B_\rho}|h-L|^2
=\frac{4\omega_n\rho^2}{(n+2)(n+4)},
\qquad a_h(\theta\rho)=\theta^2a_h(\rho).
\end{equation}
This matches the estimate obtained by discarding the modes of degree at least two.

For an ordered pair, take $V=(h-1,h+1)$. The two components are harmonic and $h-1<h+1$ everywhere. The constant pair $(-1,1)$ is the best affine approximation, and the same computation yields $a_V(\theta\rho)=\theta^2a_V(\rho)$. The example therefore checks both the affine normalization and the ordered vector form within the harmonic function class.

\subsubsection{Diagonal scale selection and capacity error budgets}
\label{ch10:subsection:diagonal-scale-budgets}
Two choices govern the replacement argument: a geometric scale at which the graph exists, and an analytic parameter that controls the capacity error. Their roles can be quantified independently.

\paragraph{The geometric scale}
Start with a hyperplane-cone tangent model $C$ and a blow-up sequence realizing it. On the corresponding rescaled varifolds, convergence on the Grassmann bundle yields
\begin{equation}
\mathcal E_{C,R_j}(M_j)\longrightarrow0,
\qquad
\mathcal D((\eta_{R_j})_\#|M_j|,C\llcorner B_1)\longrightarrow0,
\end{equation}
where $\mathcal E_{C,R}$ is the normal tilt quantity of Wang--Zhang. Their Theorem~1.9 applies after choosing one sufficiently small scale. The same choice provides the mass and height bounds used below.

A flat model $Q|P|$ leads to one graph over $P$. A model with distinct supporting planes $P_i$ leads to one $Q_i$-valued graph over each $P_i$, and each associated graph varifold is stationary. After decreasing the radius, the Lipschitz slopes are at most $\eta\le1$.

The capacity hypothesis enters the graphical improvement as follows. On each graph, the projected branch set has zero $2$-capacity. After another reduction of the radius, the mass, height, and tilt quantities satisfy Stanbury's Theorem~1.15, or its stated application to the Wang--Zhang sheeting decomposition. Thus $u_i\in C^{1,\alpha}$. A final radius $r$ is chosen so that $\overline B_r$ lies inside this graphical neighbourhood; its projected branch set is then compact in the larger graphical domain.

\paragraph{The analytic capacity parameter}
The geometric scale remains fixed while the inner cutoff parameter tends to zero. For $n\ge3$, choose a finite outer cover with $\sum a_i^{n-2}\le S$ and use~\eqref{ch10:equation:log-energy-one}. At stage $\varepsilon$,
\begin{equation}
\int|D\chi_{\mathcal C,\varepsilon}|^2
\le\frac{n\omega_nS}{(n-2)(\log(1/\varepsilon))^2}.
\end{equation}
For $n=2$, use~\eqref{ch10:equation:loglog-energy-one} at each point of the finite set. In either case, taking $\varepsilon_k\to0$ produces the input~\eqref{ch10:equation:capacity-inner-input}.

The separated cutoff $\chi_k$ is then given by~\eqref{ch10:equation:double-layer-combination}. It satisfies
\begin{equation}
\|D\chi_k\|_2
\le\|D\chi_k^\Gamma\|_2
+\|(1-\chi_k^\Gamma)D\chi^{\mathrm{out}}\|_2
\longrightarrow0,
\end{equation}
and $W_k=\chi_kW\to W$ in $W^{1,2}_0$ by~\eqref{ch10:equation:double-layer-sobolev-error}. The geometric ball remains fixed throughout this limit.

\paragraph{Weak identity and nonlinear estimates}
For $F\in L^2$, the error estimate~\eqref{ch10:equation:weak-error-separated-bound} shows that the regular-sheet identities and crossing-interface terms pass to the limit. With $W=U-V$, Lemma~\ref{ch10:lemma:ordered-flux-interface} yields
\begin{equation*}
E+\mathcal I(U,V)
=-\int(A(DU)-DU)\cdot DW,
\qquad E:=\int|DW|^2,\quad \mathcal I(U,V)\ge0.
\end{equation*}
Since $|A(p)-p|\le|p|^3/2$, the direct Young inequality $ab\le a^2+b^2/4$ yields
\begin{equation}
E\le\frac12\int|DU|^3|DW|
\le\frac12E+\frac18\int|DU|^6.
\end{equation}
Hence $E\le\frac14\int|DU|^6$. Summing over the finite collection of reference planes preserves this form.

The harmonic orthogonality $\int DV\cdot DW=0$ also yields
\begin{equation}
\int|DU|^2=\int|DV|^2+\int|DW|^2.
\end{equation}
If $|DU|\le\eta\le1$, then
\begin{equation}
0\le\int|DU|^2-\int|DV|^2
\le\frac{\eta^4}{4}\int|DU|^2.
\end{equation}
This relative estimate is independent of the capacity parameter; the latter has already disappeared in the limit.

\paragraph{Scale consistency}
For $u_s(x)=s^{-1}u(sx)$ and $v_s(x)=s^{-1}v(sx)$, the same boundary and ordering constructions apply. Direct substitution yields
\begin{equation}
\int_{B_{r/s}}|D(u_s-v_s)|^2
=s^{-n}\int_{B_r}|D(u-v)|^2,
\qquad
\int_{B_{r/s}}|Du_s|^6=s^{-n}\int_{B_r}|Du|^6.
\end{equation}
Thus the numerical absorption constant is independent of the radius. The order of operations is first to fix the graph and its traces, then to pass to the capacity limit, and only afterwards to estimate or rescale the resulting identity.

\subsubsection{Ordered selection and graphical reparametrization}
\label{ch10:subsection:ordered-selection-geometry}
The ordered scalar representation is compatible with rotations of the reference plane. We first prove the rearrangement identity used for the Sobolev components, then compute the induced metric, area element, and flux under a small rotation. These formulas are used to keep different reference planes separate.

\paragraph{Rearrangement by pairwise exchange}
For real numbers $t_1,\dots,t_Q$, let $t_{(1)}\le\cdots\le t_{(Q)}$ be their increasing rearrangement. If $t_\alpha\le t_\beta$ and $\alpha<\beta$, then swapping $t_\alpha$ and $t_\beta$ increases or preserves
\begin{equation}
|t_\alpha-s_\alpha|^2+|t_\beta-s_\beta|^2
\end{equation}
whenever $s_\alpha\le s_\beta$. Indeed, direct expansion yields
\begin{equation}
\begin{aligned}
&|t_\alpha-s_\beta|^2+|t_\beta-s_\alpha|^2
-|t_\alpha-s_\alpha|^2-|t_\beta-s_\beta|^2\\
&\qquad=2(t_\beta-t_\alpha)(s_\beta-s_\alpha)\ge0.
\end{aligned}
\end{equation}
Thus, if $t_\alpha<t_\beta$ and $s_\alpha<s_\beta$, exchanging $t_\alpha$ and $t_\beta$ preserves or increases the sum of squared distances. Iterating such exchanges proves that the increasing rearrangement minimizes
\begin{equation}
\sum_{\alpha=1}^Q|t_\alpha-s_{\pi(\alpha)}|^2
\end{equation}
over all permutations $\pi$. Therefore
\begin{equation}
\mathcal G(T,S)^2
=\frac1Q\sum_{\alpha=1}^Q|t_{(\alpha)}-s_{(\alpha)}|^2.
\end{equation}
This is the scalar identity used to identify the Almgren metric with the ordered Euclidean metric, up to the chosen normalization.

The same computation applies to differences $u(x)-u(y)$ after choosing a common permutation for the two tuples. Consequently,
\begin{equation}
\mathcal G(u(x),u(y))^2
=\frac1Q\sum_{\alpha=1}^Q|u_{(\alpha)}(x)-u_{(\alpha)}(y)|^2.
\end{equation}
Lipschitz and Sobolev estimates therefore pass to the ordered components without any local smoothness assumption at coincidence points.

\paragraph{Rotation of a scalar graph}
Let $X(x)=(x,u(x))$ and consider the rotated graph $\widetilde X(y)=O X(x)$ with $y=O_0x$, where $O_0$ is an $n\times n$ orthogonal matrix and $O$ fixes the vertical direction. Then $\widetilde u(y)=u(O_0^{-1}y)$, and the chain rule yields
\begin{equation}
D\widetilde u(y)=Du(O_0^{-1}y)O_0^{-1}.
\end{equation}
It follows that $|D\widetilde u(y)|=|Du(O_0^{-1}y)|$; hence the slope bound is unchanged. The induced metric transforms as
\begin{equation}
\widetilde g_{ij}(y)
=\delta_{ij}+D_i\widetilde u(y)D_j\widetilde u(y),
\end{equation}
and the area element satisfies
\begin{equation}
\sqrt{1+|D\widetilde u(y)|^2}\,dy
=\sqrt{1+|Du(x)|^2}\,|\det O_0|\,dx
=\sqrt{1+|Du(x)|^2}\,dx.
\end{equation}
Thus both the Dirichlet energy and the area integral are invariant under rotation.

For $A(p)=p(1+|p|^2)^{-1/2}$, the chain rule yields
\begin{equation}
A(D\widetilde u(y))
=A(Du(O_0^{-1}y))O_0^{-1}.
\end{equation}
Consequently, with $x=O_0^{-1}y$, the Jacobian matrices of the flux vector fields satisfy
\begin{equation}
D_y[A(D\widetilde u(y))]
=O_0\,D_x[A(Du(x))]\,O_0^{-1}.
\end{equation}
Equivalently, in coordinates,
\begin{equation}
\partial_{y_j}[A^\ell(D\widetilde u(y))]
=(O_0)_{\ell p}(O_0^{-1})_{qj}\,
\partial_{x_q}[A^p(Du(x))].
\end{equation}
Taking the trace and using $(O_0^{-1})_{q\ell}(O_0)_{\ell p}=\delta_{qp}$ therefore yield
\begin{equation}
\operatorname{div}_yA(D\widetilde u(y))
=\operatorname{div}_xA(Du(x)).
\end{equation}
The minimal surface equation is therefore invariant under the rotation. The same holds for the harmonic extension: if $v$ is harmonic, then $\widetilde v(y)=v(O_0^{-1}y)$ is harmonic, and
\begin{equation}
\Delta_y\widetilde v(y)=\Delta_xv(O_0^{-1}y).
\end{equation}
Hence the ordered harmonic replacement is compatible with the choice of reference plane.

\paragraph{Reference planes and common spines}
Suppose $P_1,\dots,P_J$ are distinct reference hyperplanes and $\mathcal S=\bigcap_iP_i$ is their common spine. The sheeting theorem yields a $q_i$-valued graph $u_i$ over each $P_i$ when the common spine has dimension at least $n-2$. We define the error separately on each reference plane and sum:
\begin{equation}
\sum_{i=1}^J\int_{B_r(0;P_i)}|D(u_i-v_i)|^2\,d\cL^n.
\end{equation}
The ordered scalar extension is constructed on each $B_r(0;P_i)$ independently. The corresponding ordered flux identity is also componentwise:
\begin{equation*}
\sum_{i=1}^J\sum_{\alpha=1}^{q_i}
\int_{B_r(0;P_i)}A(Du_{i,\alpha})\cdot DW_{i,\alpha}\,dx
=\sum_{i=1}^J\mathcal I_i\ge0,
\qquad \mathcal I_i=\mathcal I(U_i,V_i).
\end{equation*}
The total multiplicity is $Q=\sum_iq_i$, and the nonlinear estimate is
\begin{equation}
\sum_{i=1}^J\int_{B_r(0;P_i)}|DW_i|^2
\le C(n,Q)\sum_{i=1}^J\int_{B_r(0;P_i)}|Du_i|^6\,d\cL^n.
\end{equation}
This form covers the flat case $J=1$ without changing its meaning.

For a flat model $Q|P|$, there is only one reference plane, and the ordered $Q$-valued extension has the form described in the previous subsection. For a non-flat hyperplane cone, each plane has its own scalar normal direction, but the variational computation is otherwise identical. The common spine dimension is used only to guarantee the sheeting hypothesis, not to merge the graphs.

\paragraph{Ordered boundary selection under reparametrization}
If $g_1\le\cdots\le g_Q$ are ordered boundary data on $\partial B_r$, then the rotated data $\widetilde g_\alpha(y)=g_\alpha(O_0^{-1}y)$ remain ordered. Their harmonic extensions satisfy $\widetilde v_\alpha(y)=v_\alpha(O_0^{-1}y)$, and hence
\begin{equation}
\widetilde v_1\le\cdots\le\widetilde v_Q
\qquad\text{in }B_r.
\end{equation}
The strict convexity argument is invariant under rotation: for any ordered competitor $\widetilde W$, define $W(x)=\widetilde W(O_0x)$ and apply the scalar Dirichlet principle on the original coordinates. This yields uniqueness in every rotated frame.

The variational boundary-energy estimate is also invariant under rotation:
\begin{equation}
\int_{B_r}|D\widetilde V|^2\,dy
=\int_{B_r}|DV|^2\,dx
\le C(n,r)\|g\|_{H^{1/2}(\partial B_r)}^2.
\end{equation}
Thus boundary stability is intrinsic to the ordered construction and holds in every rotated coordinate chart. This is useful when different reference planes require different rotations.

The reparametrization analysis shows that ordering, energy, weak form, and boundary stability are geometric statements rather than coordinate-dependent constructions. The exterior cutoff is analyzed next, including the radius adjustment needed before mollification.

\subsubsection{Exterior patching and mollification}
\label{ch10:subsection:exterior-cutoff-mollification}
The exterior function is a patch rather than a second vanishing cutoff. Its plateau near the boundary separates the trace region from the interior capacity transition.

\paragraph{An explicit exterior profile}
Let $0<a<b<r$ and define
\begin{equation}
\chi_0^{\mathrm{out}}(x)=
\max\left\{0,\min\left\{1,\frac{|x|-a}{b-a}\right\}\right\}.
\end{equation}
It vanishes on $\overline B_a$, equals one outside $B_b$, and has Lipschitz gradient at most $(b-a)^{-1}$. To make the plateaux explicit, replace $a$ by $a_0=3a/4$ and $b$ by $b_0=(b+r)/2$ in the same formula. Mollify at scale
\begin{equation*}
\varepsilon<\frac14\min\{a,r-b\}.
\end{equation*}
Since $a_0-\varepsilon>a/2$ and $b_0+\varepsilon<r$, the mollified function vanishes on $B_{a/2}$ and equals one near $\partial B_r$. Moreover, the inequality $b_0-a_0>(b-a)/2$ holds, and hence the gradient is bounded by $2/(b-a)$.

This profile is compatible with a compact branch set $\Gamma\subset B_{a/2}$. The inner cutoffs act inside $B_a$, while the exterior profile is already one near the boundary. The exterior profile preserves the boundary trace without introducing a second vanishing boundary factor.

\paragraph{The separated combination and its gradient}
With $\chi_k=1-(1-\chi_k^\Gamma)(1-\chi^{\mathrm{out}})$, direct expansion yields
\begin{equation}
1-\chi_k=(1-\chi_k^\Gamma)(1-\chi^{\mathrm{out}}),
\end{equation}
and
\begin{equation}
D\chi_k=(1-\chi^{\mathrm{out}})D\chi_k^\Gamma
-(1-\chi_k^\Gamma)D\chi^{\mathrm{out}}.
\end{equation}
The support of the first term lies in the inner region, while the second contains a fixed smooth gradient multiplied by a sequence tending to zero. Consequently,
\begin{equation}
\|D\chi_k\|_2^2
\le2\|D\chi_k^\Gamma\|_2^2
+2\int(1-\chi_k^\Gamma)^2|D\chi^{\mathrm{out}}|^2\,dx
\longrightarrow0.
\end{equation}
This is the gradient property used in the Sobolev approximation.

\paragraph{Zero trace by approximation}
Let $\varphi_j\in C_c^\infty(B_r)$ satisfy $\varphi_j\to W$ in $W^{1,2}(B_r)$. For each fixed $k$, the bounded Lipschitz multiplier $\chi_k$ yields
\begin{equation}
\chi_k\varphi_j\in W^{1,2}_0(B_r),\qquad
\chi_k\varphi_j\longrightarrow\chi_kW
\quad\text{in }W^{1,2}(B_r).
\end{equation}
Since $W^{1,2}_0$ is closed, we obtain that $\chi_kW$ has zero trace. The conclusion follows entirely from approximation in $W^{1,2}_0$, with the exterior patch treating the boundary region separately.

Combining the trace property with the product rule yields
\begin{equation}
D(\chi_kW)-DW=(\chi_k-1)DW+WD\chi_k.
\end{equation}
For bounded $W$, both terms tend to zero in $L^2$. The approximation therefore belongs to the test class of both the regular-sheet equation and the harmonic extension.

\subsubsection{Weak closure of the ordered harmonic replacements}
\label{ch10:subsection:weak-closure-replacements}
The ordered harmonic extensions, their weak identities, and their energy errors must pass to the limit in a fixed order. The graph convergence produced by the sheeting theorem is compatible with this requirement.

\paragraph{Convergence of boundary data}
Let $u_j$ be ordered scalar graphs with uniformly bounded slopes, and let $v_j$ be their ordered harmonic extensions on a fixed ball $B_r$. Suppose $u_j\to u$ in $C^1(\overline B_r)$. Then the ordered boundary selections satisfy $g_j\to g$ in $H^{1/2}(\partial B_r;\bR^Q)$, and hence $v_j\to v$ in $W^{1,2}(B_r;\bR^Q)$ by the boundary-stability estimate.

For every fixed $\varphi\in W^{1,2}_0(B_r;\bR^Q)$, it follows that
\begin{equation}
\int_{B_r}DV_j\cdot D\varphi
\longrightarrow\int_{B_r}DV\cdot D\varphi.
\end{equation}
The harmonic orthogonality therefore holds for the limit $v$ as well. In particular,
\begin{equation}
\int_{B_r}DV\cdot DW=0
\end{equation}
for every zero-trace $W$ obtained as a limit of $W_j=U_j-V_j$.

The maximum principle yields
\begin{equation}
\sup_{B_r}|V_j|\le\sup_{\partial B_r}|g_j|.
\end{equation}
If $g_j$ is uniformly bounded, then $V_j$ is uniformly bounded; hence $W_j=U_j-V_j$ is uniformly bounded. This is the boundedness needed for the double-layer approximation and for the error estimate $\|W_jD\chi_k\|_2\le\|W_j\|_\infty\|D\chi_k\|_2$.

\paragraph{Passing the weak identity to the limit}
For each $j$, choose the inner cutoff for the projected branch set of $u_j$ and combine it with the fixed exterior patch. The regular-sheet and crossing-interface calculation yields
\begin{equation*}
\sum_\alpha\int A(Du_{j,\alpha})\cdot D(\chi_kW_{j,\alpha})\,dx
=\mathcal I_{j,k}\ge0.
\end{equation*}
We first fix $j$ and let $k\to\infty$. The double-layer convergence $\chi_kW_j\to W_j$ in $W^{1,2}$ yields
\begin{equation}
\sum_\alpha\int A(Du_{j,\alpha})\cdot DW_{j,\alpha}\,dx
=\mathcal I_j\ge0.
\end{equation}
We then let $j\to\infty$. The graph and boundary-stability estimates yield $W_j\to W$ in $W^{1,2}$, and the slope bound yields $A(Du_j)\to A(Du)$ in $L^2$. Consequently,
\begin{equation}
\sum_\alpha\int A(Du_\alpha)\cdot DW_\alpha\,dx
=\mathcal I\ge0.
\end{equation}
The capacity approximation is completed at fixed $j$ before the graph limit is taken. Strong convergence identifies $\mathcal I$ as the limit of the nonnegative terms $\mathcal I_j$. 

The harmonic orthogonality passes to the limit in the same way. Since $V_j\to V$ in $W^{1,2}$ and $W_j\to W$ in $W^{1,2}$, we have
\begin{equation}
\int DV_j\cdot DW_j
\longrightarrow\int DV\cdot DW.
\end{equation}
Thus $\int DV\cdot DW=0$, and the exact defect identity holds for the limit graph with the limiting nonnegative interface term:
\begin{equation*}
\int|DW|^2+\mathcal I
=-\sum_\alpha\int(A(Du_\alpha)-Du_\alpha)\cdot DW_\alpha,
\qquad \mathcal I\ge0.
\end{equation*}

\paragraph{Closedness of the energy estimate}
For every $j$, the sixth-power estimate yields
\begin{equation}
\int|DW_j|^2
\le\frac14\sum_\alpha\int|Du_{j,\alpha}|^6.
\end{equation}
The right-hand side converges by the slope bound and dominated convergence. Since $DW_j\to DW$ in $L^2$, continuity of the norm yields directly
\begin{equation}
\int|DW_j|^2\longrightarrow\int|DW|^2,
\qquad
\sum_\alpha\int|Du_{j,\alpha}|^6
\longrightarrow\sum_\alpha\int|Du_\alpha|^6.
\end{equation}
Taking limits in the finite-stage estimate therefore yields
\begin{equation}
\int|DW|^2
\le\frac14\sum_\alpha\int|Du_\alpha|^6.
\end{equation}
Thus the sixth-power estimate is closed under graph convergence, with the same constant because the absorption argument uses only the slope bound and the total multiplicity.

The energy identity also passes to the limit:
\begin{equation}
\int|DU_j|^2=\int|DV_j|^2+\int|DW_j|^2
\longrightarrow\int|DU|^2=\int|DV|^2+\int|DW|^2.
\end{equation}
If $|Du_{j,\alpha}|\le\eta$ for every $j$ and $\alpha$, then
\begin{equation}
0\le\int|DU_j|^2-\int|DV_j|^2
\le C\eta^4\int|DU_j|^2.
\end{equation}
Taking $j\to\infty$ yields the same relative error for the limit. The $O(\eta^4)$ energy capture therefore holds for the limit as well.

\paragraph{Closedness under scaling}
For every $s>0$, the rescaled functions are
\begin{equation*}
u_{j,s}(x)=s^{-1}u_j(sx),\qquad
v_{j,s}(x)=s^{-1}v_j(sx),\qquad
W_{j,s}=u_{j,s}-v_{j,s}.
\end{equation*}
Then
\begin{equation}
DW_{j,s}(x)=DW_j(sx),
\end{equation}
and hence
\begin{equation}
\int_{B_{r/s}}|DW_{j,s}|^2
=s^{-n}\int_{B_r}|DW_j|^2,
\qquad
\int_{B_{r/s}}|Du_{j,s}|^6
=s^{-n}\int_{B_r}|Du_j|^6.
\end{equation}
The scale-invariant estimate therefore holds for every $j$. Taking $j\to\infty$ preserves it. The same scaling applies to the $L^2$ height error and to the relative factor $\eta^4$.

For multiple reference planes, the convergence is taken component by component. If $u_{j,i}\to u_i$ on each $B_r(0;P_i)$, then the closedness argument yields
\begin{equation}
\sum_i\int_{B_r(0;P_i)}|DW_i|^2
\le C(n,Q)\sum_i\int_{B_r(0;P_i)}|Du_i|^6\,d\cL^n,
\qquad Q=\sum_iQ_i.
\end{equation}
Each component is treated in the same limit order, and the final sum is finite.

\paragraph{Consistency with stationary graph convergence}
The preceding closure is based on convergence in $W^{1,2}$ and the slope bound. This is compatible with varifold convergence: the sheeting theorem first supplies graphical convergence and slope control, after which the ordered harmonic replacements and their weak identities converge in the Sobolev sense.

The final estimate is therefore valid for the limiting graph as well as for every approximant. The capacity condition enters at the graphical level and is checked on each component. The weak identity, energy orthogonality, and nonlinear error estimate are then inherited by the limit through the closedness argument just given.

The ordered harmonic replacement is therefore stable under graph convergence and scaling, and the approximation error remains controlled by the explicit double-layer construction.

\subsubsection{Radial covering energies and tail estimates}
\label{ch10:subsection:radial-covering-tails}
The explicit energy formulas admit a direct covering interpretation. They also explain how local compact pieces can be exhausted without changing the fixed graph scale.

\paragraph{Overlapping covers}
For $n\ge3$, the exact energy of one profile is
\begin{equation}
E_i(\varepsilon)
=\frac{n\omega_n a_i^{n-2}(1-\varepsilon^{n-2})}
{(n-2)(\log(1/\varepsilon))^2}.
\end{equation}
At almost every point, the gradient of $\min_i\chi_{\varepsilon,i}$ coincides with the gradient of an active profile. Therefore
\begin{equation}
|D\min_i\chi_{\varepsilon,i}|^2
\le\sum_i|D\chi_{\varepsilon,i}|^2,
\qquad
\int|D\chi_{\mathcal C,\varepsilon}|^2\le\sum_iE_i(\varepsilon).
\end{equation}
The estimate sums the profile energies using the active-index gradient identity. Since $\sum a_i^{n-2}\le S$, the right-hand side is at most $n\omega_nS/((n-2)(\log(1/\varepsilon))^2)$.

The support volume of a single transition is
\begin{equation}
|B_{a_i}\setminus B_{\varepsilon a_i}|
=\omega_na_i^n(1-\varepsilon^n).
\end{equation}
This volume enters the dominated-convergence terms, whereas the Dirichlet energy is governed by $a_i^{n-2}(\log(1/\varepsilon))^{-2}$.

\paragraph{The endpoint energy revisited}
For $n=2$, the substitution $t=\log(1/\rho)$ yields $dt=-d\rho/\rho$. Thus, with the notation of~\eqref{ch10:equation:loglog-parameters},
\begin{equation}
\int_{\varepsilon a}^{a}\frac{d\rho}{\rho(\log(1/\rho))^2}
=\int_{a_0}^{b_\varepsilon}\frac{dt}{t^2}
=\frac1{a_0}-\frac1{b_\varepsilon}.
\end{equation}
Multiplication by $2\pi/D_\varepsilon^2$ yields~\eqref{ch10:equation:loglog-energy-one}. The endpoint values $\chi_\varepsilon(\varepsilon a)=0$ and $\chi_\varepsilon(a)=1$ show that the function is Lipschitz across the two transition boundaries.

As $\varepsilon\downarrow0$,
\begin{equation}
D_\varepsilon
=\log\left(1+\frac{\log(1/\varepsilon)}{a_0}\right)
\sim\log\log(1/\varepsilon).
\end{equation}
Consequently, the energy has order $(\log\log(1/\varepsilon))^{-1}$. A finite set requires only a finite sum of such terms.

\paragraph{Exhaustion of a relatively closed branch set}
The replacement is performed on a ball compactly contained in the graphical neighbourhood. For a local exhaustion, choose compact pieces $\Gamma_j=\Gamma\cap\overline B_{r_j}$ with $r_j\uparrow r$. At stage $j$, choose $a_j$ with $\Gamma_j\Subset B_{a_j}\Subset B_r$ and construct an exterior patch which vanishes on $B_{a_j}$ and equals one near $\partial B_r$. The patch is rebuilt at each stage, rather than assumed to cover every $\Gamma_j$. On each $\Gamma_j$, the explicit construction yields $\chi_{j,k}$ with energy tending to zero as $k\to\infty$.

For every $\delta_j>0$, select $k_j$ such that
\begin{equation}
\|D\chi_{j,k_j}^\Gamma\|_2<\delta_j,
\qquad
\|(\chi_{j,k_j}^\Gamma-1)F\|_2<\delta_j,
\end{equation}
where $F$ is the fixed finite collection of functions $W,DW,A(DU)$ used in the weak identity. The outer-patch term $\|(1-\chi_{j,k_j}^\Gamma)D\chi_j^{\mathrm{out}}\|_2$ also tends to zero by dominated convergence. These cutoffs vanish near the compact piece $\Gamma_j$, not necessarily near the remainder $\Gamma\setminus\Gamma_j$. Consequently, this exhaustion supplies only the local compact-piece construction. Whenever the entire projected branch set is compactly contained in a fixed graphical ball, Lemma~\ref{ch10:lemma:double-layer-capacity-approximation} supplies the global zero-capacity approximation used in the replacement theorem directly on that ball. This preserves the fixed graph scale and distinguishes the local exhaustion from the global approximation.

\paragraph{Measure and capacity hypotheses}
For $n\ge3$, the $\sigma$-finiteness condition on $\cH^{n-2}$ implies zero $2$-capacity; see~\cite[Theorem~4.16]{ch10:EG2015}. For $n=2$, countability suffices because points have zero $2$-capacity. The explicit formulas above provide a direct proof on compact $\cH^{n-2}$-finite pieces, while the general theorem uses only the resulting capacity condition.

\subsubsection{Projected capacities and multiscale checks}
\label{ch10:subsection:projected-capacity-checks}
Projecting a graphical singular set preserves the sufficient measure conditions used for the capacity approximation. The explicit constructions can also be checked on overlapping covers and on a set of positive finite $\cH^{n-2}$-measure.

\paragraph{Lipschitz images of finite-measure sets}
Let $\pi$ be $1$-Lipschitz on $\bR^n$ and let $E$ have $\sigma$-finite $\cH^{n-2}$-measure. Write $E=\bigcup_jE_j$ with $\cH^{n-2}(E_j)<\infty$. Hausdorff measure does not increase under $1$-Lipschitz maps; hence
\begin{equation}
\cH^{n-2}(\pi(E_j))\le\cH^{n-2}(E_j)<\infty.
\end{equation}
Consequently, the image $\pi(E)$ is $\sigma$-finite for the same exponent. For $n\ge3$, this implies zero $2$-capacity by~\cite[Theorem~4.16]{ch10:EG2015}; for $n=2$, countability yields the corresponding conclusion.

More generally, if $F$ is $L$-Lipschitz, then $\widetilde\pi=L^{-1}F$ is $1$-Lipschitz and $F(E)=L\widetilde\pi(E)$. A dilation preserves the relevant measure finiteness, while capacity is transported only by a bi-Lipschitz graphical coordinate system. Thus the sufficient condition can be checked in any such coordinate system.

\paragraph{Finite outer covers}
Suppose $\Gamma$ is compact and $\cH^{n-2}(\Gamma)<\infty$. By the definition of Hausdorff measure, for every $\tau>0$ and every sufficiently small $\rho>0$, there is a cover by sets $U_i$ of diameter less than $\rho$ such that
\begin{equation}
\sum_i\left(\frac{\operatorname{diam}U_i}{2}\right)^{n-2}
\le\frac{2^{n-2}}{\omega_{n-2}}\cH^{n-2}(\Gamma)+\tau.
\end{equation}
Enlarge each $U_i$ to a ball of radius $a_i=2\operatorname{diam}U_i$ and use compactness to extract a finite subcover. Then $U_i\subset B_{a_i/2}(x_i)$ for any $x_i\in U_i$, and the factor $4^{n-2}$ can be absorbed into $S$. With these choices,
\begin{equation}
\Gamma\subset\bigcup_{i=1}^N B_{a_i/2}(x_i),
\qquad \sum_i a_i^{n-2}\le S<\infty,
\end{equation}
where $S$ depends on $\cH^{n-2}(\Gamma),\tau$ and the normalization, but not on the small parameter $\varepsilon$ in the cutoff. Refining $\rho$ at subsequent stages yields pointwise convergence outside $\Gamma$.

The same covering mechanism applies to sets of positive finite $\cH^{n-2}$-measure: the cutoff energy becomes small through $(\log(1/\varepsilon))^{-2}$, rather than through a vanishing cover sum $\sum a_i^{n-2}$.

\paragraph{The minimum of finitely many Lipschitz cutoffs}
Let $\chi=\min_{1\le i\le N}\chi_i$, where every $\chi_i$ is Lipschitz. On a common full-measure set, all $\chi_i$ and $\chi$ are differentiable. At such a point $x$, choose an active index $i_0$ with $\chi(x)=\chi_{i_0}(x)$. For every direction $e$ and every $t>0$, the minimizing property yields
\begin{equation}
\frac{\chi(x+te)-\chi(x)}{t}
\le\frac{\chi_{i_0}(x+te)-\chi_{i_0}(x)}{t}.
\end{equation}
Letting $t\downarrow0$ yields $D\chi(x)e\le D\chi_{i_0}(x)e$. Replacing $e$ by $-e$ yields the reverse inequality, and hence
\begin{equation}
D\chi(x)e=D\chi_{i_0}(x)e.
\end{equation}
Since $i_0$ is one of the finitely many indices,
\begin{equation}
|D\chi(x)e|\le\max_i|D\chi_i(x)e|\le\max_i|D\chi_i(x)|.
\end{equation}
Therefore
\begin{equation}
|D\chi(x)|^2\le\sum_i|D\chi_i(x)|^2
\qquad\text{a.e.}
\end{equation}
Integration justifies the overlapping-cover energy estimate without an extra factor $N$.

\paragraph{A positive-measure model in dimension three}
Let $\Gamma=\{0\}\times[-1/2,1/2]$ in $\bR^3$. Although $\cH^1(\Gamma)=1$, choose $N$ outer balls of radius $a=2/N$ centered along the segment. Their inner halves cover $\Gamma$, and
\begin{equation}
\sum_i a_i=N\cdot\frac2N=2.
\end{equation}
For each ball, use the profile with inner radius $\varepsilon a$ and outer radius $a$. The total minimum-cutoff energy is bounded by
\begin{equation}
\frac{3\omega_3}{(3-2)(\log(1/\varepsilon))^2}
\sum_i a_i(1-\varepsilon)
=\frac{6\omega_3(1-\varepsilon)}{(\log(1/\varepsilon))^2}.
\end{equation}
This tends to zero despite the positive $\cH^1$-measure of $\Gamma$. The example isolates the mechanism used in the general finite-measure proof.

\paragraph{Weak-form error after projection}
Suppose a projected branch set satisfies one of these sufficient conditions. Let $\chi_k$ be the separated double-layer sequence. For every $F\in L^2$,
\begin{equation}
\left|\int F\cdot D(\chi_kW-W)\right|
\le\|(\chi_k-1)F\|_2\|DW\|_2
+\|W\|_\infty\|F\|_2\|D\chi_k\|_2.
\end{equation}
The first term is controlled by convergence outside $\Gamma$, and the second by the radial energy. The same inequality applies independently on every reference plane, after which the resulting nonnegative ordered-interface terms are summed.

\subsection{Flux identities and weak formulations}
\label{ch10:subsection:flux-weak-group}
The flux expansion now converts the exact defect identity into quantitative energy and height estimates.

\begin{proposition}
\label{ch10:proposition:bi-lipschitz-capacity}
Let $F:A\to B$ be a $C^1$ bi-Lipschitz map between open subsets of $\bR^n$, and let $\Gamma\subset B$ have zero $2$-capacity. If $\chi_k$ are cutoffs for $\Gamma$ with $\chi_k\to1$ outside $\Gamma$ and $\|D\chi_k\|_{L^2(B)}\to0$, then $\eta_k=\chi_k\circ F$ satisfy the corresponding convergence on $A$.
\end{proposition}
\begin{proof}
Set $\Lambda=\max\{\operatorname{Lip}(F),\operatorname{Lip}(F^{-1})\}$ and $\Gamma'=F^{-1}(\Gamma)$. Then $\eta_k=0$ near $\Gamma'$ and $\eta_k\to1$ outside $\Gamma'$. By the chain rule and the Jacobian bound for the inverse change of variables,
\begin{equation}
|D\eta_k(x)|\le\Lambda|D\chi_k(F(x))|,
\qquad |J_{F^{-1}}(y)|\le\Lambda^n.
\end{equation}
Consequently, putting $y=F(x)$ gives
\begin{equation}
\begin{aligned}
\int_A|D\eta_k(x)|^2\,dx
&\le\Lambda^2\int_A|D\chi_k(F(x))|^2\,dx\\
&\le\Lambda^{n+2}\int_B|D\chi_k(y)|^2\,dy
\longrightarrow0.
\end{aligned}
\end{equation}
The $L^2$ convergence $\eta_kW\to W$ follows by dominated convergence for every bounded $W\in W^{1,2}_0(A)$. The gradient error decomposes as
\begin{equation}
D(\eta_kW)-DW=(\eta_k-1)DW+WD\eta_k,
\end{equation}
and both terms tend to zero. Thus zero trace and strong $W^{1,2}$ approximation are preserved under the coordinate change.
\end{proof}
\begin{remark}
This computation transfers the sufficient capacity condition between equivalent graphical coordinates. The projected branch set still requires its own capacity or measure hypothesis.
\end{remark}

\subsubsection{Flux expansion and normalized error forms}
\label{ch10:subsection:variation-geometry}
The minimal graph flux determines the nonlinear defect in the replacement identity. Its algebraic expansion uses only the slope bound and leads directly to the sixth-power and height-error estimates.

\paragraph{Derivative of the area flux}
For $F(p)=\sqrt{1+|p|^2}$, put $A(p)=DF(p)=p(1+|p|^2)^{-1/2}$. Direct differentiation yields
\begin{equation}
DA(p)=(1+|p|^2)^{-1/2}I
-(1+|p|^2)^{-3/2}p\otimes p.
\end{equation}
For every $\xi\in\bR^n$,
\begin{equation}
\label{ch10:equation:flux-quadratic-form}
\langle DA(p)\xi,\xi\rangle
=(1+|p|^2)^{-1/2}|\xi|^2
-(1+|p|^2)^{-3/2}(p\cdot\xi)^2.
\end{equation}
Cauchy--Schwarz implies
\begin{equation}
(1+|p|^2)^{-3/2}|\xi|^2
\le\langle DA(p)\xi,\xi\rangle
\le(1+|p|^2)^{-1/2}|\xi|^2.
\end{equation}
Thus the flux is uniformly elliptic on every bounded slope region.

For a regular scalar graph, stationarity in the vertical direction yields the weak identity
\begin{equation}
\int A(Du)\cdot D\varphi\,dx=0
\end{equation}
for compactly supported tests. The ordered replacement uses this identity only on regular sheets; the capacity approximation supplies its global form.

\paragraph{Exact first nonlinear term}
Let $f(s)=1-(1+s)^{-1/2}$. Since $f(0)=0$ and $f'(s)=\frac12(1+s)^{-3/2}$,
\begin{equation}
0\le f(s)\le\frac{s}{2},\qquad s\ge0.
\end{equation}
Consequently,
\begin{equation}
\label{ch10:equation:flux-cubic-bound}
|A(p)-p|
=|p|\left(1-(1+|p|^2)^{-1/2}\right)
\le\frac12|p|^3.
\end{equation}
This estimate holds for every $p$, independently of any Taylor expansion.

For the next term, Taylor's formula for $(1+s)^{-1/2}$ yields
\begin{equation}
(1+s)^{-1/2}
=1-\frac{s}{2}
+\frac34s^2\int_0^1(1-t)(1+ts)^{-5/2}\,dt.
\end{equation}
With $R_3(p)=A(p)-p+\frac12|p|^2p$, substituting $s=|p|^2$ gives
\begin{equation}
R_3(p)
=\frac34|p|^2p\int_0^1(1-t)(1+t|p|^2)^{-5/2}\,dt.
\end{equation}
Since $0\le1-t\le1$ and $(1+t|p|^2)^{-5/2}\le1$,
\begin{equation}
\label{ch10:equation:flux-fifth-bound}
|R_3(p)|\le\frac38|p|^5.
\end{equation}
The expansion is therefore an integral identity with an explicit remainder, yielding an exact bound on $R_3$.

\paragraph{The defect identity and its first consequence}
Let $W=U-V$. The exact global defect identity gives
\begin{equation*}
E+\mathcal I(U,V)
=-\int(A(DU)-DU)\cdot DW,
\qquad E:=\int|DW|^2,\quad \mathcal I(U,V)\ge0.
\end{equation*}
Using~\eqref{ch10:equation:flux-cubic-bound} and the direct Young inequality $ab\le a^2+b^2/4$,
\begin{equation}
E\le\frac12\int|DU|^3|DW|
\le\frac12E+\frac18\int|DU|^6.
\end{equation}
Absorbing the common term yields
\begin{equation}
\label{ch10:equation:normalized-sixth-flux}
E\le\frac14\int|DU|^6.
\end{equation}
If $|DU|\le\eta\le1$, then
\begin{equation}
E\le\frac{\eta^4}{4}\int|DU|^2.
\end{equation}
Since $\int DV\cdot DW=0$,
\begin{equation}
0\le\int|DU|^2-\int|DV|^2
=E\le\frac{\eta^4}{4}\int|DU|^2.
\end{equation}
This is the relative energy-capture estimate.

\paragraph{The leading defect and the next order}
Using $R_3$, the defect identity can be written more precisely as
\begin{equation*}
E+\mathcal I(U,V)=\frac12\int|DU|^2DU\cdot DW
-\int R_3(DU)\cdot DW,
\qquad \mathcal I(U,V)\ge0.
\end{equation*}
Since $DW=DU-DV$,
\begin{equation}
\int|DU|^2DU\cdot DV
=\int|DU|^4-2E-2\mathcal I(U,V)-2\int R_3(DU)\cdot DW.
\end{equation}
This exact identity separates the fourth-order graph term from the harmonic cross term.

The remainder satisfies
\begin{equation}
\left|\int R_3(DU)\cdot DW\right|
\le\frac38\int|DU|^5|DW|
\le\delta E+\frac9{128\delta}\int|DU|^{10}.
\end{equation}
The leading cubic term also yields
\begin{equation}
\left|\frac12\int|DU|^2DU\cdot DW\right|
\le\delta E+\frac1{16\delta}\int|DU|^6.
\end{equation}
After absorption, one obtains a sixth- and tenth-power estimate, while~\eqref{ch10:equation:normalized-sixth-flux} already suffices for the main theorem.

\paragraph{Height error and its normalization}
Zero-trace Poincar\'e on the ordered vector yields
\begin{equation}
\int_{B_r}|W|^2
\le C(n)r^2\int_{B_r}|DW|^2
\le C(n)r^2\int_{B_r}|DU|^6.
\end{equation}
Dividing by $r^{n+2}$ produces the scale-invariant form
\begin{equation}
\label{ch10:equation:normalized-height-flux}
r^{-n-2}\int_{B_r}|W|^2
\le C(n)r^{-n}\int_{B_r}|DU|^6.
\end{equation}
The left side is the squared height error of the ordered graph from its harmonic replacement. The right side is a normalized sixth-power gradient integral.

For $u_s(x)=s^{-1}u(sx)$ and $v_s(x)=s^{-1}v(sx)$,
\begin{equation}
W_s(x)=s^{-1}W(sx),\qquad DW_s(x)=DW(sx).
\end{equation}
Substitution shows that both sides of~\eqref{ch10:equation:normalized-height-flux} are unchanged. The estimate is therefore compatible with every subsequent scale.

\paragraph{Affine height comparison}
Let $a_U(r)=r^{-n-2}\inf_L\int_{B_r}|U-L|^2$ and $E_U(r)=r^{-n}\int_{B_r}|DU|^6$, where $L$ ranges over vector-valued affine maps. Then
\begin{equation}
a_V(r)
\le2a_U(r)+2r^{-n-2}\int_{B_r}|W|^2
\le2a_U(r)+CE_U(r).
\end{equation}
On $B_{\theta r}$, harmonic affine decay, the mean-value Poincar\'e estimate, and the localized defect estimate~\eqref{ch10:equation:inner-energy-outer-control} yield
\begin{equation}
a_U(\theta r)
\le C\theta^2a_V(r)+C\theta^{-n-2}E_U(r).
\end{equation}
Combining the two yields
\begin{equation}
a_U(\theta r)
\le C\theta^2a_U(r)
+C\bigl(\theta^2+\theta^{-n-2}\bigr)E_U(r).
\end{equation}
With the additional local replacement-energy bound~\eqref{ch10:equation:local-replacement-energy}, the corresponding inner-scale form is
\begin{equation}
a_U(\theta r)
\le C\theta^2a_U(r)
+C\theta^2E_U(r)+C\theta^{-n-2}E_U(\theta r).
\end{equation}
Both forms use the same fixed outer replacement in the harmonic affine decay; the second form records the extra localization hypothesis explicitly.

\paragraph{Reference-plane summation}
For graphs $U_i,V_i$ on $B_r(0;P_i)$, put $W_i=U_i-V_i$. The preceding computations yield, component by component,
\begin{equation}
\sum_i\int|DW_i|^2
\le\frac14\sum_i\int|DU_i|^6.
\end{equation}
The normalized height estimate becomes
\begin{equation}
\sum_i r^{-n-2}\int_{B_r(0;P_i)}|W_i|^2
\le C(n)\sum_i r^{-n}\int_{B_r(0;P_i)}|DU_i|^6.
\end{equation}
All quantities are defined on their own reference planes, and only the scalar nonnegative estimates are summed.

\subsubsection{Worked checks for the ordered replacement}
\label{ch10:subsection:worked-checks}
Explicit calculations isolate the algebraic and scaling properties used above. They also supply a direct verification of the optimal Allard exponent.

\paragraph{An ordered harmonic pair}
For an explicit ordered example, let $g_1(x)=-x_1$ and $g_2(x)=x_1$ on $\partial B_1$. Their harmonic extensions are
\begin{equation}
v_1(x)=-x_1,\qquad v_2(x)=x_1.
\end{equation}
The pair is ordered and satisfies $|Dv_1|^2+|Dv_2|^2=2$. For any other ordered extension $W=(w_1,w_2)$ with the same trace, the scalar Dirichlet principle yields
\begin{equation}
\int|Dv_1|^2\le\int|Dw_1|^2,
\qquad
\int|Dv_2|^2\le\int|Dw_2|^2.
\end{equation}
Summation proves global minimality, and equality in either line implies the corresponding scalar equality. If $U=V+Z$ with $Z\in W^{1,2}_0$, the harmonic weak identity yields
\begin{equation}
\int|DU|^2=\int|DV|^2+\int|DZ|^2.
\end{equation}
The example demonstrates order and harmonic orthogonality using only the ordered Sobolev components.

\paragraph{Radial graphs and the optimal Allard exponent}
Fix $p>n$ and choose $2-n/p<\beta<2$. On $B_1$, consider
\begin{equation}
u_\beta(x)=|x|^\beta,\qquad r=|x|.
\end{equation}
The graph has density one at the origin, and
\begin{equation}
Du_\beta(x)=\beta r^{\beta-2}x,
\qquad |Du_\beta(x)-Du_\beta(0)|=\beta r^{\beta-1}.
\end{equation}
Its scalar mean curvature in the graph convention is
\begin{equation}
H_\beta
=r^{1-n}\partial_r\left(\frac{r^{n-1}\beta r^{\beta-1}}
{\sqrt{1+\beta^2r^{2\beta-2}}}\right).
\end{equation}
Since $\beta>1$, expansion of the square root yields
\begin{equation}
H_\beta
=\beta(n+\beta-2)r^{\beta-2}
+O(r^{3\beta-4})\qquad(r\downarrow0).
\end{equation}
Therefore
\begin{equation}
\int_{B_1}|H_\beta|^p\,dx
\le C\int_0^1r^{p(\beta-2)+n-1}\,dr<\infty,
\end{equation}
because $p(\beta-2)+n>0$ by the choice of $\beta$. The generalized mean curvature is locally in $L^p$ away from the origin as well; hence the graph satisfies the density-one Allard hypotheses.

The weak mean-curvature interpretation at the origin requires an additional check. Put $F_\beta=Du_\beta/\sqrt{1+|Du_\beta|^2}$. Then $F_\beta$ is continuous and $F_\beta(0)=0$. For every $\varphi\in C_c^\infty(B_1)$, integration on $B_1\setminus B_\rho$ yields
\begin{equation*}
\int_{B_1\setminus B_\rho}F_\beta\cdot D\varphi\,dx
=-\int_{B_1\setminus B_\rho}H_\beta\varphi\,dx
+\int_{\partial B_\rho}\varphi F_\beta\cdot\nu\,d\sigma.
\end{equation*}
The boundary term is bounded by
\begin{equation*}
C\rho^{\beta-1}\cH^{n-1}(\partial B_\rho)
=C'\rho^{n+\beta-2}\longrightarrow0,
\end{equation*}
because $\beta>2-n/p>1$. Letting $\rho\downarrow0$ proves that the distributional divergence of $F_\beta$ is represented by the pointwise $L^p$ function $H_\beta$, with no additional singular measure at the origin. Thus the generalized mean curvature of the graph belongs to $L^p_{\mathrm{loc}}$.

On the other hand,
\begin{equation}
\frac{|Du_\beta(x)-Du_\beta(0)|}{|x|^\alpha}
=\beta|x|^{\beta-1-\alpha}
\end{equation}
is unbounded whenever $\alpha>\beta-1$. Given any $\alpha>1-n/p$, choose $\beta$ with
\begin{equation}
2-\frac np<\beta<1+\alpha.
\end{equation}
Then $H_\beta\in L^p$, but $Du_\beta$ is not $\alpha$-H\"older continuous at the origin. The exponent $1-n/p$ is therefore optimal under the stated mean-curvature hypothesis.

\paragraph{Flux expansion and absorption constants}
For $A(p)=p(1+|p|^2)^{-1/2}$, set $f(s)=1-(1+s)^{-1/2}$. Then
\begin{equation}
f'(s)=\frac12(1+s)^{-3/2}\le\frac12,
\qquad 0\le f(s)\le\frac s2.
\end{equation}
Thus $|A(p)-p|\le|p|^3/2$ for every $p$. In the defect identity, the direct Young inequality $ab\le a^2+b^2/4$ shows that $E=\int|DW|^2$ obeys
\begin{equation}
E\le\frac12\int|DU|^3|DW|
\le\frac12E+\frac18\int|DU|^6.
\end{equation}
Absorbing the common term yields $E\le\frac14\int|DU|^6$. This direct computation fixes the numerical factor $1/4$ in the Euclidean ordered norm.

The higher-order remainder $R_3(p)=A(p)-p+\frac12|p|^2p$ satisfies
\begin{equation}
R_3(p)=|p|^2p\left(\frac38+O(|p|^2)\right)
=O(|p|^5).
\end{equation}
Insertion into the defect identity displays the leading cubic term and a tenth-power integral after Young absorption:
\begin{equation}
E\le C\int|DU|^6+C'\int|DU|^{10}.
\end{equation}
The sixth-power estimate follows directly from the sharper pointwise bound above.

\paragraph{Radial cutoff identities}
For $n\ge3$, the change of variables $\rho=a_i t$ yields
\begin{equation}
\int_{\varepsilon a_i}^{a_i}\rho^{n-3}\,d\rho
=a_i^{n-2}\int_\varepsilon^1t^{n-3}\,dt
=\frac{a_i^{n-2}(1-\varepsilon^{n-2})}{n-2}.
\end{equation}
Together with~\eqref{ch10:equation:log-gradient-one}, this is exactly~\eqref{ch10:equation:log-energy-one}. For $n=3$, it reduces to
\begin{equation}
E_i(\varepsilon)
=\frac{3\omega_3a_i(1-\varepsilon)}{(\log(1/\varepsilon))^2}.
\end{equation}

For $n=2$, take $a=e^{-2}$ as a concrete outer radius. Then $a_0=2$ and
\begin{equation}
E(\varepsilon)
=\frac{2\pi}{D_\varepsilon^2}
\left(\frac12-\frac1{2+\log(1/\varepsilon)}\right),
\qquad
D_\varepsilon=\log\left(1+\frac{\log(1/\varepsilon)}2\right).
\end{equation}
This explicit formula tends to zero and agrees with direct radial integration.

\paragraph{Multiple reference planes and scaling}
Suppose $U_i,V_i$ are defined on $B_r(0;P_i)$ and satisfy the replacement estimate on each plane. With $W_i=U_i-V_i$,
\begin{equation}
\sum_i\int|DW_i|^2
\le\frac14\sum_i\int|DU_i|^6.
\end{equation}
Each function remains on its own reference plane under $u_{i,s}(x)=s^{-1}u_i(sx)$ and $v_{i,s}(x)=s^{-1}v_i(sx)$, and both sides scale by $s^{-n}$. The relative estimate
\begin{equation}
0\le\sum_i\int|DU_i|^2-\sum_i\int|DV_i|^2
\le\frac{\eta^4}{4}\sum_i\int|DU_i|^2
\end{equation}
therefore retains the same form at every scale.

\begin{theorem}
\label{ch10:theorem:optimal-regularity-regular-point}
Let $V$ be an integral $n$-varifold in $\Omega\subset\bR^{n+1}$, let $\xi\in\spt\|V\|$, and suppose that its generalized mean curvature belongs to $L^p_{\mathrm{loc}}(\|V\|)$ for some $p>n$. If
\begin{equation*}
\Theta^n(\|V\|,\xi)=1,
\end{equation*}
then there are $\rho>0$, a rotation $O$, and $u\in C^{1,1-n/p}$ such that $V$ is represented in $B_\rho(\xi)$ by the corresponding single-valued graph, with $Du(0)=0$. If $V$ is stationary, the graph is smooth and real analytic; in that case, for every $k\ge1$ and every sufficiently small $r>0$, the graphical coordinates satisfy
\begin{equation*}
\sup_{B_{r/2}^n(0)}|D^ku|
\le C(n,k)r^{1-k}
\left(\fint_{B_r^n(0)}|u-u_{B_r^n(0)}|^2\,d\cL^n\right)^{1/2}.
\end{equation*}
\end{theorem}

\begin{remark}
Theorem~\ref{ch10:theorem:optimal-regularity-regular-point} is the density-one formulation of Allard's classical theorem, including its classical exponent $1-n/p$. It fixes the support and density conventions required by the later branching analysis. In the stationary case, the analytic improvement is the standard elliptic bootstrap for the minimal surface equation. Allard's density-one input produces one graph, whereas the sheeting-admissible setting of Theorem~\ref{ch10:theorem:harmonic-approximation-branching} requires a separate ordered multivalued replacement on every reference plane.
\end{remark}
\begin{corollary}
\label{ch10:corollary:intro-regular-graph}
Let $V$ belong to the stable immersed class of Definition~\ref{ch10:definition:stable-class}, and let $\xi\in\reg V$ satisfy $\Theta^n(\|V\|,\xi)=1$. Then, after a rotation and restriction to a sufficiently small ball, the varifold $V$ is a single-valued smooth minimal graph with vanishing gradient at $\xi$.
\end{corollary}

\begin{theorem}
\label{ch10:theorem:universal-epsilon-regularity}
Let $V$ be a stationary integral $n$-varifold in the stable immersed class, let $x_0\in\spt\|V\|$, and assume $\|V\|(B_2(x_0))\le\Lambda$. Let $P$ be a hyperplane through $x_0$. There exists $\eps_0=\eps_0(n,\Lambda)>0$ such that if
\begin{equation*}
\omega_n^{-1}\|V\|(B_1(x_0))\le1+\eps_0
\end{equation*}
and the local Hausdorff distance from $\spt\|V\|\cap B_1(x_0)$ to $P\cap B_1(x_0)$ is less than $\eps_0$, then the varifold $V$ is represented in $B_{1/2}(x_0)$ by a single-valued smooth minimal graph $u$. In particular, the graph $u$ belongs to $C^{1,1-n/p}$ for every $p>n$ and
\begin{equation*}
\sup_{B_{1/2}}|D^2u|\le C(n,\Lambda).
\end{equation*}
On $B_{1/4}(x_0)$, every higher derivative $D^ku$ admits a bound depending only on $n,\Lambda,k$. More generally, at every scale $r>0$ on which the Allard graph exists on $B_r(x_0)$ with its slope bound in force,
\begin{equation*}
\sup_{B_{r/2}(x_0)}|D^ku|
\le C(n,\Lambda,k)r^{1-k}
\left(\fint_{B_r^n(0)}|u-u_{B_r^n(0)}|^2\,d\cL^n\right)^{1/2}.
\end{equation*}
\end{theorem}

\begin{remark}
The graph existence is Allard's epsilon-regularity theorem, and the higher derivative bounds follow from the minimal surface equation. The support-center and local-mass hypotheses specify the scale and density framework in which these two regularity mechanisms apply. The Schoen--Simon--Yau curvature estimates and Bellettini's extension concern stable immersed hypersurfaces in their respective dimension ranges~\cite{ch08:SchoenSimonYau1975,ch10:Bellettini2025}. Once Allard has produced a single-valued graph, the estimates here instead come from uniform ellipticity of the differentiated minimal surface equation. Consequently, every order $D^ku$ admits an interior bound in every dimension $n$, with the stated dependence on $n,\Lambda,k$, and the second derivative estimate is obtained on an intermediate ball before restriction to the target balls. For the scale form, apply Lemma~\ref{ch10:lemma:mse-interior} to $w_{x_0,r}(y)=2r^{-1}u(x_0+ry/2)$ on $B_2$. With $u_{x_0,r}(y)=r^{-1}u(x_0+ry)$, one has $w_{x_0,r}(y)=2u_{x_0,r}(y/2)$ and $D^ku_{x_0,r}(y)=r^{k-1}D^ku(x_0+ry)$; substitution yields the displayed estimate after absorbing $2^k$ into $C(n,\Lambda,k)$.
\end{remark}

\subsection{Geometric regularity inputs}
\label{ch10:subsection:geometric-inputs-group}
The final collection records the external regularity theorems with their exact function classes and smallness hypotheses.

\subsubsection{Allard regularity and sheeting inputs}
\label{ch10:subsection:geometric-inputs}
The following is the density-one consequence of Allard's theorem; see~\cite[Section~8]{ch08:Allard1972} and the exposition in~\cite{ch10:Simon1983}.

\begin{theorem}
\label{ch10:theorem:allard}
Let $V$ be an integral $n$-varifold with $H_V\in L^p_{\mathrm{loc}}$ for some $p>n$, and let $\xi\in\spt\|V\|$ satisfy $\Theta^n(\|V\|,\xi)=1$. There is a small scale on which the density excess and the normalized $L^p$ mean curvature satisfy the Allard threshold. Consequently, the varifold $V$ is a single-valued $C^{1,1-n/p}$ graph near $\xi$.
\end{theorem}
\begin{remarkstar}
A related perspective appears in double-layer weighted cutoffs on rectifiable sets and stable minimal varifolds \cite{zeng:ch08}. The present chapter uses capacity and harmonic replacement to pass from rectifiable-set bounds to branching Allard regularity; this clarifies which estimates are intrinsic to the current construction and which belong to the cited framework.
\end{remarkstar}

\begin{theorem}
\label{ch10:theorem:sheeting-inputs}
In Definition~\ref{ch10:definition:stable-class}:
\begin{enumerate}
\item Near a hyperplane with multiplicity, Bellettini's theorem yields ordered Lipschitz graphs, with slopes controlled by the tilt excess; Stanbury's Theorem~1.15 improves them to $C^{1,\alpha}$ graphs. If the prescribed singular set is $\cH^{n-2}$-null, the graphs are smooth~\cite[Theorems~4--6 and Remark~1.7]{ch10:Bellettini2025},~\cite[Theorem~1.15]{ch10:Stanbury2026}.
\item Near a hyperplane cone or a classical cone satisfying the Wang--Zhang hypotheses, the branched sheeting theorem yields multivalued Lipschitz graphs over the reference planes, and Stanbury's argument improves them to $C^{1,\alpha}$ graphs~\cite[Theorem~1.9]{ch10:WangZhang2026},~\cite[Theorem~1.15 and the subsequent discussion]{ch10:Stanbury2026}.
\item If $\cH^{n-2}(\sing V)=0$, the Minter--Xiao theorem yields the optimal $n-7$ regularity and compactness theory~\cite[Theorem~A and Remarks~0.1--0.2]{ch10:MX2026}.
\item Wang--Zhang yields the sharp $n-3$ bound for $\bE$ in the stable-class closure; Naber--Valtorta yields countable rectifiability of the standard stratum containing it~\cite[Theorem~1.3 and Remark~1.4]{ch10:WangZhang2026},~\cite[Theorem~1.5]{ch10:NV2020}.
\item Stanbury's Corollary~1.16 yields $\dim_{\mathrm H}\sing_\star V\le n-2$ for the full non-immersed singular set of the limit. For $Q$-valued $C^1$ harmonic functions, his Theorem~1.3 yields countable $(n-2)$-rectifiability of the branch set~\cite{ch10:Stanbury2026}. Perturbative Schauder estimates for stationary graphs appear in~\cite{ch10:Luchese2026}.
\end{enumerate}
\end{theorem}

\begin{remark}
Stanbury's branch-set rectifiability applies specifically to $Q$-valued $C^1$ harmonic functions, while the stable-class arguments below use Wang--Zhang and Naber--Valtorta. The Rectifiable--Reifenberg theorem of~\cite{ch10:NV2017} requires integrated displacement. Standard-stratum rectifiability below is instead supplied by Theorem~1.5 of~\cite{ch10:NV2020}. Theorem~1.4 of~\cite{ch10:NV2020} concerns quantitative strata and contains Minkowski and Hausdorff-measure estimates. Theorem~1.5 concerns the classical standard strata and asserts countable rectifiability.
\end{remark}

\begin{corollary}
\label{ch10:corollary:normalized-height}
Under the hypotheses and conclusions of Theorem~\ref{ch10:theorem:harmonic-approximation-branching}, the normalized height error satisfies
\begin{equation*}
\sum_i r^{-n-2}\int_{B_r(0;P_i)}|u_i-v_i|^2\,d\cL^n
\le \frac1{4\lambda_{1,n}}\sum_i r^{-n}\int_{B_r(0;P_i)}|Du_i|^6\,d\cL^n.
\end{equation*}
\end{corollary}

\begin{corollary}
\label{ch10:corollary:closed-harmonic-replacement}
Let $(U_j,H_j)$ be ordered Dirichlet pairs on a fixed ball for which the defect identity of Theorem~\ref{ch10:theorem:harmonic-approximation-branching} holds, with common boundary trace within each $j$ and uniformly bounded slopes. If $U_j\to U$ and $H_j\to H$ in $W^{1,2}$, and if $DU_j\to DU$ in $L^6$, then $W_j=U_j-H_j$ satisfies $W_j\to W=U-H$ in $W^{1,2}$ and
\begin{equation*}
\int|DW_j|^2\longrightarrow\int|DW|^2,
\qquad
\int|DW|^2\le\frac14\int|DU|^6.
\end{equation*}
The same limiting estimate holds for a finite sum of such components.
\end{corollary}

\begin{corollary}
\label{ch10:corollary:higher-order-defect}
Under the hypotheses of Theorem~\ref{ch10:theorem:harmonic-approximation-branching}, suppressing the finite component sum, let $A(p)=p(1+|p|^2)^{-1/2}$ and $R_3(p)=A(p)-p+\frac12|p|^2p$. The exact remainder satisfies
\begin{equation*}
|R_3(p)|\le\frac38|p|^5.
\end{equation*}
Moreover, with $W=U-V$ and $E=\int|DW|^2$, let $\mathcal I_{U,V}\ge0$ be the ordered-interface term supplied by Lemma~\ref{ch10:lemma:ordered-flux-interface}. The defect identity has the exact form
\begin{equation*}
E+\mathcal I_{U,V}=\frac12\int|DU|^2DU\cdot DW-\int R_3(DU)\cdot DW.
\end{equation*}
The term $\mathcal I_{U,V}$ vanishes in the absence of transverse crossings; in general its nonnegativity suffices for every subsequent estimate.
Moreover, for every $\delta>0$,
\begin{equation*}
\left|\int R_3(DU)\cdot DW\right|
\le\delta E+\frac{9}{128\delta}\int|DU|^{10}.
\end{equation*}
\end{corollary}

\section{Proofs}
\label{ch10:section:proofs}
The main estimates are proved in the order in which their geometric and analytic inputs become available.
\subsection{Proof of Theorem~\ref{ch10:theorem:optimal-regularity-regular-point}}
\label{ch10:subsection:proof-thm11}
\label{ch10:section:proof-thm11}
The density and mean-curvature normalizations are reduced first, after which Allard's graph theorem supplies the local representation.
\begin{proof}
For $V_r=(\eta_{\xi,r})_\#V$, $\eta_{\xi,r}(x)=r^{-1}(x-\xi)$, we have
\begin{equation*}
\|V_r\|(B_1)=r^{-n}\|V\|(B_r(\xi)),\qquad
H_r(y)=rH_V(\xi+ry),
\end{equation*}
and hence
\begin{equation*}
\begin{aligned}
r^{1-n/p}\|H_V\|_{L^p(B_r;\|V\|)}
&=\left(r^{p-n}\int_{B_r(\xi)}|H_V|^p\,d\|V\|\right)^{1/p}\\
&=\left(\int_{B_1}|H_r|^p\,d\|V_r\|\right)^{1/p}.
\end{aligned}
\end{equation*}
Since $\Theta^n(\|V\|,\xi)=1$ and $1-n/p>0$,
\begin{equation*}
\omega_n^{-1}r^{-n}\|V\|(B_r(\xi))\longrightarrow1,
\qquad
r^{1-n/p}\|H_V\|_{L^p(B_r;\|V\|)}\longrightarrow0 .
\end{equation*}
For every Allard threshold $\eps>0$, sufficiently small $r$ therefore satisfies
\begin{equation*}
\omega_n^{-1}r^{-n}\|V\|(B_r(\xi))\le1+\eps,
\qquad
r^{1-n/p}\|H_V\|_{L^p(B_r;\|V\|)}<\eps .
\end{equation*}
Theorem~\ref{ch10:theorem:allard} gives the single-valued graph. Aligning $T_\xi M$ with $\bR^n\times\{0\}$ gives $Du(0)=0$. In the stationary case,
\begin{equation*}
\operatorname{div}A(Du)=0,\qquad |Du|\le1
\quad\Longrightarrow\quad u\in C^\infty
\end{equation*}
by Lemma~\ref{ch10:lemma:mse-interior}; real analyticity follows from elliptic bootstrapping.

For the derivative estimate, set
\begin{equation*}
u_r(y)=r^{-1}u(ry),\qquad
w_r(y)=2u_r(y/2)=2r^{-1}u(ry/2).
\end{equation*}
Then $|Dw_r|\le1$ and
\begin{equation*}
\begin{aligned}
D^kw_r(y)&=2^{1-k}r^{k-1}D^ku(ry/2),\\
\left(\fint_{B_2}|w_r-(w_r)_{B_2}|^2\right)^{1/2}
&=\frac2r\left(\fint_{B_r^n(0)}|u-u_{B_r^n(0)}|^2\right)^{1/2}.
\end{aligned}
\end{equation*}
Lemma~\ref{ch10:lemma:mse-interior}, applied to $w_r$ with $\eta=1$, yields
\begin{equation*}
2^{1-k}r^{k-1}\sup_{B_{r/2}^n(0)}|D^ku|
\le\frac{2C(n,1,k)}r
\left(\fint_{B_r^n(0)}|u-u_{B_r^n(0)}|^2\right)^{1/2}.
\end{equation*}
Multiplication by $2^{k-1}r^{1-k}$ proves the claim with $C(n,k)=2^kC(n,1,k)$.
\end{proof}

\begin{remark}
\label{ch10:remark:allard-method-comparison}
The local graph statement is a direct application of Allard's theorem. De Lellis--Spadaro's harmonic-approximation theory for area-minimizing currents addresses a different variational class~\cite{ch10:DLSGradient2014,ch10:DLSCenter2016,ch10:DLSBlowup2016}; their center-manifold construction provides a different approximation mechanism. For stable immersions, the conformal method of Catino--Mastrolia--Roncoroni provides a separate route to curvature rigidity~\cite{ch10:CatinoMastroliaRoncoroni2024}. The argument here instead uses the density and $L^p$ normalization of Allard, followed by elliptic regularity of the graph.
\end{remark}

\subsection{Proof of Theorem~\ref{ch10:theorem:harmonic-approximation-branching}}
\label{ch10:subsection:proof-thm12}
\label{ch10:section:proof-thm12}
The replacement is constructed first on each reference plane; the nonlinear defect is then estimated in the ordered Sobolev norm.
\begin{proof}
We first construct the local multi-valued representation.
Choose a blow-up sequence realizing $C$. Its Grassmann convergence gives
\begin{equation*}
\mathcal E_{C,R_j}(M_j)+\mathcal D((\eta_{R_j})_\#|M_j|,C\llcorner B_1)
\longrightarrow0 .
\end{equation*}
Theorem~\ref{ch10:theorem:sheeting-inputs} therefore applies at a sufficiently small fixed scale. Writing $C=\sum_i q_i|P_i|$, we obtain stationary $Q_i$-valued Lipschitz graphs with
\begin{equation*}
U_i=(u_{i,1},\dots,u_{i,Q_i}),\qquad |Du_{i,\alpha}|\le\eta\le1,
\qquad Q=\sum_iQ_i .
\end{equation*}
The flat model $Q|P|$ is the single-component case. For each projected branch set $\Gamma_i$,
\begin{equation*}
\operatorname{cap}_2(\Gamma_i)=0
\quad\text{or}\quad
\cH^{n-2}(\Gamma_i)\ \sigma\text{-finite}
\quad\xrightarrow{\text{Lemma~\ref{ch10:lemma:finite-measure-double-truncation}}}\quad
\operatorname{cap}_2(\Gamma_i)=0 .
\end{equation*}
If the graphical improvement is used, Stanbury's Theorem~1.15 additionally gives $u_i\in C^{1,\alpha}$ after further scale reduction. Fix $r$ with $\overline B_r(0;P_i)$ compactly contained in each graphical ball.

Next, we construct the ordered harmonic extension and derive the exact global defect identity.
For each $i$, we let $V_i=(v_{i,1},\dots,v_{i,Q_i})$ be the ordered scalar harmonic extension of the ordered trace of $U_i=(u_{i,1},\dots,u_{i,Q_i})$. Theorem~\ref{ch10:theorem:ordered-dirichlet} yields existence, order, and uniqueness. Write $W_i=U_i-V_i$. Then $W_i$ is a bounded vector function in $W^{1,2}_0$ with zero trace; boundedness of $V_i$ follows from the scalar maximum principle.

Lemma~\ref{ch10:lemma:double-layer-capacity-approximation} yields $W_{i,k}=\chi_{k,i}W_i$ supported away from the projected branch set and converging strongly to $W_i$ in $W^{1,2}_0$. On the regular sheets and at their crossing interfaces, Lemma~\ref{ch10:lemma:ordered-flux-interface} gives
\begin{equation*}
\sum_{\alpha=1}^{Q_i}\int_{B_r(0;P_i)} A(Du_{i,\alpha})\cdot DW_{i,k,\alpha}\,dx
=\mathcal I_{i,k}\ge0,
\qquad A(p)=\frac{p}{\sqrt{1+|p|^2}}.
\end{equation*}
The estimate~\eqref{ch10:equation:weak-error-separated-bound}, with $F_\alpha=A(Du_{i,\alpha})$, passes this identity to the limit:
\begin{equation*}
\sum_{\alpha=1}^{Q_i}\int_{B_r(0;P_i)} A(Du_{i,\alpha})\cdot DW_{i,\alpha}\,dx
=\mathcal I_i\ge0,
\qquad \mathcal I_{i,k}\to\mathcal I_i.
\end{equation*}
The scalar harmonic equations and zero trace also yield $\int DV_i\cdot DW_i=0$. Subtraction therefore yields the exact identity
\begin{equation}
\label{ch10:equation:multi-valued-ibp}
\int|DW_i|^2+\mathcal I_i
=-\sum_{\alpha=1}^{Q_i}\int
\bigl(A(Du_{i,\alpha})-Du_{i,\alpha}\bigr)\cdot DW_{i,\alpha}\,dx,
\qquad \mathcal I_i\ge0.
\end{equation}
All subsequent absorption inequalities follow after discarding $\mathcal I_i$. 

We then estimate the nonlinear remainder.
For $s\ge0$, the function $f(s)=1-(1+s)^{-1/2}$ satisfies $f(0)=0$ and $f'(s)\le1/2$. Hence
\begin{equation}
\label{ch10:equation:A-bound}
|A(p)-p|=|p|\left(1-\frac1{\sqrt{1+|p|^2}}\right)
\le\frac12|p|^3.
\end{equation}
The binomial expansion also yields
\begin{equation}
\label{ch10:equation:taylor-a}
A(p)=p-\frac12|p|^2p+\frac38|p|^4p+O(|p|^7).
\end{equation}
Consequently, the remainder used below has cubic, rather than quartic, leading order.

Put $E_i=\int|DW_i|^2$. Substituting~\eqref{ch10:equation:A-bound} into~\eqref{ch10:equation:multi-valued-ibp} and using $ab\le a^2+b^2/4$, we obtain
\begin{equation}
\label{ch10:equation:absorption}
\begin{aligned}
E_i
&\le\frac12\sum_\alpha\int|Du_{i,\alpha}|^3|DW_{i,\alpha}|\,dx\\
&\le\frac12E_i+\frac18\sum_\alpha\int|Du_{i,\alpha}|^6\,dx.
\end{aligned}
\end{equation}
Absorbing the common term yields
\begin{equation}
E_i\le\frac14\sum_\alpha\int|Du_{i,\alpha}|^6\,dx.
\end{equation}
Summation over $i$ proves~\eqref{ch10:equation:harmonic-approx-estimate}. In the Euclidean norm on the ordered vector, the factor is $1/4$; the usual $C(n,Q)$ notation is therefore also valid. Lemma~\ref{ch10:lemma:slope-flux-absorption} gives the exact pointwise refinement
\begin{equation}
\label{ch10:equation:component-slope-sharp}
E_i\le\sum_\alpha\int\Phi(Du_{i,\alpha})^2|Du_{i,\alpha}|^6\,dx
\le\frac14\sum_\alpha\int|Du_{i,\alpha}|^6\,dx.
\end{equation}
The first inequality retains the nonlinear flux weight, while the second recovers the uniform constant.

The energy orthogonality $\int DV_i\cdot DW_i=0$ yields
\begin{equation*}
\int|DU_i|^2=\int|DV_i|^2+\int|DW_i|^2.
\end{equation*}
Summing~\eqref{ch10:equation:component-slope-sharp} over $i$ and using $\Phi\le1/2$ and $|DU_i|^6\le\eta^4|DU_i|^2$ give
\begin{equation*}
\begin{aligned}
0&\le\sum_i\int(|DU_i|^2-|DV_i|^2)
=\sum_i E_i\\
&\le\sum_i\int\Phi(DU_i)^2|DU_i|^6
\le\frac14\sum_i\int|DU_i|^6
\le\frac{\eta^4}{4}\sum_i\int|DU_i|^2,
\end{aligned}
\end{equation*}
which is~\eqref{ch10:equation:slope-sharp-energy}.
The Rayleigh quotient characterization of the first Dirichlet eigenvalue yields the sharp zero-trace Poincar\'e inequality on a ball~\cite[Chapter~I, Section~5]{ch14:Chavel1984}:
\begin{equation*}
\int_{B_r(0;P_i)}|W_i|^2\,d\cL^n
\le\frac{r^2}{\lambda_{1,n}}\int_{B_r(0;P_i)}|DW_i|^2\,d\cL^n.
\end{equation*}
Using~\eqref{ch10:equation:component-slope-sharp} and summing over $i$ therefore yield
\begin{equation*}
\begin{aligned}
\sum_i r^{-n-2}\int_{B_r(0;P_i)}|u_i-v_i|^2\,d\cL^n
&\le\frac1{\lambda_{1,n}}
\sum_i r^{-n}\int_{B_r(0;P_i)}\Phi(Du_i)^2|Du_i|^6\,d\cL^n\\
&\le\frac1{4\lambda_{1,n}}
\sum_i r^{-n}\int_{B_r(0;P_i)}|Du_i|^6\,d\cL^n\\
&\le\frac{\eta^4}{4\lambda_{1,n}}
\sum_i r^{-n}\int_{B_r(0;P_i)}|Du_i|^2\,d\cL^n,
\end{aligned}
\end{equation*}
which is~\eqref{ch10:equation:slope-sharp-height}. The bound $\Phi\le1/2$ also yields the uniform form recorded in Corollary~\ref{ch10:corollary:normalized-height}.

For $u_{i,s}(x)=s^{-1}u_i(sx)$ and $v_{i,s}(x)=s^{-1}v_i(sx)$, direct substitution yields
\begin{equation*}
\int_{B_{r/s}}|DW_{i,s}|^2=s^{-n}\int_{B_r}|DW_i|^2,
\qquad
\int_{B_{r/s}}|Du_{i,s}|^6=s^{-n}\int_{B_r}|Du_i|^6.
\end{equation*}
Thus the estimate is scale invariant. Summing these identities over the reference planes completes the proof.
\end{proof}

\begin{remark}
\label{ch10:remark:branching-proof-comparison}
The capacity step is aligned with the removable-singularity mechanism of Bellettini--Li--Parise--Sarnataro, whose Corollary~B.6 constructs cutoffs with vanishing relative Dirichlet energy~\cite{ch10:BLPS2026}. The explicit radial profiles quantify that input for codimension-two sets, while the exterior patch preserves the zero-trace class.

Krummel--Wickramasekera obtain fine asymptotic and structural information for branch sets of two-valued harmonic and stationary graphs~\cite{ch10:KWHarmonic2013,ch10:KWDirichlet2018,ch10:KWStationary2021}. Those theorems address the local branch structure itself. The replacement argument here has the narrower analytic goal of comparing a graph with its ordered scalar harmonic extension. Its separated double-layer organization keeps the inner capacity error and the boundary treatment independent; all details needed here are proved in the preceding sections.
\end{remark}

\subsection{Proof of Theorem~\ref{ch10:theorem:tri-equivalence}}
\label{ch10:subsection:proof-thm13}
\label{ch10:section:proof-thm13}
The two measure directions are treated separately, with local regular centers chosen before using the non-branch structure theorem.
\begin{proof}
If $\bB(V)=\varnothing$, then $\sing V=\bE(V)$. Fix $x\in\spt\|V\|$ and $\delta>0$. Since
\begin{equation*}
\begin{aligned}
\cH^{n-2}(\Sigma)<\infty\ &\Longrightarrow\ \cH^n(\Sigma)=0,\\
\|V\|(U)>0\quad
&\text{whenever $U$ is relatively open in $\spt\|V\|$ and $U\ne\varnothing$}.
\end{aligned}
\end{equation*}
there is $y\in M\cap B_\delta(x)$. Wang--Zhang's Theorem~1.3 applies to the constant sequence $\widetilde V=(T_{-y})_\#V$, for which $0\in\widetilde M$. After translating back and covering by countable local balls,
\begin{equation*}
\bB(V)=\varnothing
\quad\Longrightarrow\quad
\dim_{\mathrm H}\sing V\le n-3
\quad\Longrightarrow\quad
\cH^{n-2}(\sing V)=0 .
\end{equation*}
Conversely, Minter--Xiao's Theorem~A and Remark~0.2 give
\begin{equation*}
\begin{aligned}
\cH^{n-2}(\sing V)=0
&\Longrightarrow\quad
\dim_{\mathrm H}\sing V\le n-7,\qquad
\sing V\subset\mathcal S^{n-7}(V)\\
&\Longrightarrow\quad \bB(V)=\varnothing .
\end{aligned}
\end{equation*}
Naber--Valtorta's Theorem~1.5 supplies countable $(n-7)$-rectifiability~\cite{ch10:NV2020}. Finally,
\begin{equation*}
\sing V\subset\mathcal S^{n-7}(V)
\quad\Longrightarrow\quad
\dim_{\mathrm H}\sing V\le n-7
\quad\Longrightarrow\quad
\cH^{n-2}(\sing V)=0 .
\end{equation*}
The low-dimensional conventions are those of Minter--Xiao's Remark~0.1.
\end{proof}

\begin{remark}
\label{ch10:remark:tri-proof-comparison}
The planar-frequency program of Krummel--Wickramasekera develops detailed asymptotics for area-minimizing currents~\cite{ch10:KWPlanar2023}. Its higher-order asymptotics and local topology are developed further in~\cite{ch10:KWPartIII2026}. Minter--Stanbury prove that area-minimizing hypersurfaces mod $p$ do not admit immersed branch points, and obtain an $n-3$ bound under their corresponding hypotheses~\cite{ch10:MinterStanbury2026}. Those minimizing-class results differ from the stable-class equivalence here, which is assembled from Minter--Xiao, Wang--Zhang, and Naber--Valtorta.

Simon's prescribed closed singular sets arise for strictly stable hypersurfaces in non-Euclidean, higher-codimension models~\cite{ch10:Simon2023Arbitrary}. Those examples belong to different hypotheses and ambient geometries and therefore leave the Euclidean stable-class dimension bounds unchanged.
\end{remark}

\subsection{Proof of Theorem~\ref{ch10:theorem:compactness}}
\label{ch10:subsection:proof-compactness}
The varifold subsequence and its singular-set structure are established first; the replacement estimates are then passed to the limit under the stated Sobolev convergence.
\begin{proof}
We next pass to the varifold limit and verify nonvanishing.
The uniform local mass bounds give a subsequence $V_j\rightharpoonup V$. Allard's integral compactness theorem preserves integrality, and for every $X\in C_c^1$,
\begin{equation*}
\delta V(X)=\lim_{j\to\infty}\delta V_j(X)=0 .
\end{equation*}
By Definition~\ref{ch10:definition:stable-class} and monotonicity,
\begin{equation*}
0\in\spt\|V_j\|,\qquad
\|V_j\|(B_s(0))\ge\omega_ns^n .
\end{equation*}
For $0<s<r<R<1$, weak convergence and upper semicontinuity on compact sets give
\begin{equation}
\label{ch10:equation:nonzero-limit-mass}
\begin{aligned}
\|V\|(B_R(0))
&\ge\|V\|(\overline B_r(0))
\ge\limsup_j\|V_j\|(\overline B_r(0))\\
&\ge\liminf_j\|V_j\|(B_s(0))
\ge\omega_ns^n .
\end{aligned}
\end{equation}
Taking $s\uparrow r$ and $r\uparrow R$ yields $\|V\|(B_R(0))\ge\omega_nR^n$, hence $0\in\spt\|V\|$.

We then identify the local singular-set structure.
Fix $x\in\spt\|V\|\cap B_1(0)$. Support convergence supplies $x_j\in\spt\|V_j\|$ with $x_j\to x$. Since
\begin{equation*}
\cH^{n-2}(\Sigma_j)<\infty\quad\Longrightarrow\quad \cH^n(\Sigma_j)=0,
\end{equation*}
and every relatively open support subset has positive stationary mass, $M_j$ is dense in $\spt\|V_j\|$. Choose $y_j\in M_j$ with $|y_j-x_j|<1/j$ and set
\begin{equation}
\widetilde V_{j,x}=(T_{-y_j})_\#V_j,\qquad T_{-y_j}(z)=z-y_j,
\qquad
\widetilde V_{j,x}\rightharpoonup(T_{-x})_\#V=:\widetilde V_x .
\end{equation}
After restriction to a fixed small ball, the mass and singular-measure bounds remain uniform and $0\in\widetilde M_j$. Wang--Zhang's Theorem~1.3 therefore gives
\begin{equation*}
\begin{aligned}
\bE(\widetilde V_x)&=\varnothing &&(n=2),\\
\bE(\widetilde V_x)&\text{ is discrete near $0$} &&(n=3),\\
\dim_{\mathrm H}\bE(\widetilde V_x)&\le n-3 &&(n\ge4).
\end{aligned}
\end{equation*}
Remark~1.4 and Naber--Valtorta's Theorem~1.5 imply
\begin{equation*}
\bE(\widetilde V_x)\subset\mathcal S^{n-3}(\widetilde V_x),
\qquad
\bE(\widetilde V_x)\text{ is countably }(n-3)\text{-rectifiable}.
\end{equation*}
Stanbury's Corollary~1.16, with the same normalization, yields
\begin{equation}
\dim_{\mathrm H}\sing_\star V\le n-2,
\qquad \sing_\star V=\sing V ,
\end{equation}
where the last identification uses Definition~\ref{ch10:definition:regular-points}. Translation by $x$ and a countable covering prove the local assertions.

We now consider the additional capacity class.
Remark~\ref{ch10:remark:finite-measure-vs-capacity-class} places every $V_j$ in Luchese's zero-capacity immersed class. Steps~1--5 of Theorem~12 supply the immersed representation and local $C^1$ graph decompositions~\cite{ch10:LucheseSmall2026}. Under the additional limiting-graph hypothesis,
\begin{equation*}
\operatorname{cap}_2(\Gamma)=0
\quad\text{or}\quad
\cH^{n-2}(\Gamma)\ \sigma\text{-finite}
\quad\Longrightarrow\quad
\operatorname{cap}_2(\Gamma)=0 ,
\end{equation*}
where the implication follows from Lemma~\ref{ch10:lemma:finite-measure-double-truncation}. Bi-Lipschitz transport, countable capacity subadditivity, and the separate treatment of $T$ in Step~6 give
\begin{equation*}
\operatorname{cap}_{2,V}(\sing V)=0 .
\end{equation*}
Thus $V$ belongs to Luchese's class and simultaneously to the varifold closure of Definition~\ref{ch10:definition:stable-class}.

Finally, we pass to the limit in the replacement estimates.
On every fixed graphical component, Theorem~\ref{ch10:theorem:harmonic-approximation-branching} applies to $(U_j,H_j)$. Put $W_j=U_j-H_j$ and $W=U-H$. By hypothesis and Theorem~\ref{ch10:theorem:ordered-dirichlet},
\begin{equation*}
W_j\in W_0^{1,2},\qquad W_j\longrightarrow W\in W_0^{1,2},
\qquad DU_j\longrightarrow DU\ \text{in }L^6 .
\end{equation*}
Consequently,
\begin{equation*}
E_j:=\int|DW_j|^2\longrightarrow E:=\int|DW|^2,
\qquad
\int|DU_j|^6\longrightarrow\int|DU|^6 .
\end{equation*}
The finite-stage identity is
\begin{equation*}
E_j+\mathcal I_j=-\int(A(DU_j)-DU_j)\cdot DW_j,
\qquad \mathcal I_j\ge0 .
\end{equation*}
Since $A$ is globally Lipschitz, $A(DU_j)\to A(DU)$ in $L^2$; hence the right-hand side converges and
\begin{equation*}
\mathcal I_j\longrightarrow\mathcal I\ge0,\qquad
E+\mathcal I=-\int(A(DU)-DU)\cdot DW .
\end{equation*}
Lemma~\ref{ch10:lemma:slope-flux-absorption} therefore gives
\begin{equation*}
E\le\int\Phi(DU)^2|DU|^6\le\frac14\int|DU|^6 .
\end{equation*}
Zero-trace Poincar\'e and $|DU|\le\eta\le1$ yield
\begin{equation*}
\begin{aligned}
r^{-n-2}\int_{B_r}|U-H|^2
&\le\frac1{\lambda_{1,n}}r^{-n}\int_{B_r}|D(U-H)|^2\\
&\le\frac1{\lambda_{1,n}}r^{-n}\int_{B_r}\Phi(DU)^2|DU|^6\\
&\le\frac1{4\lambda_{1,n}}r^{-n}\int_{B_r}|DU|^6
\le\frac{\eta^4}{4\lambda_{1,n}}r^{-n}\int_{B_r}|DU|^2 .
\end{aligned}
\end{equation*}
Finite summation over components preserves both estimates. On a chart with local $C^1$ convergence in Step~2 of Luchese's theorem, restriction to a smaller closed ball gives
\begin{equation*}
U_j\to U\ \text{in }W^{1,2},\qquad DU_j\to DU\ \text{in }L^6,
\qquad g_j\to g\ \text{in }H^{1/2}.
\end{equation*}
Section~\ref{ch10:subsection:weak-closure-replacements} then gives $H_j\to H$ in $W^{1,2}$, so no additional convergence hypothesis is needed on such charts.
\end{proof}

\section{Applications}
\label{ch10:section:applications}
The preceding results are now specialized to the principal regularity and structural conclusions.
\subsection{Optimal regularity at regular points}
\label{ch10:subsection:application-regular-point}
Allard's graph representation specializes here to the density-one immersed setting.
\begin{corollary}
\label{ch10:theorem:application-regular-point}
Let $M^{n}\subset\bR^{n+1}$ be a two-sided properly immersed stable minimal hypersurface, let $V$ be the integral varifold induced by $M$, and fix $p\in(n,\infty)$ (in the minimal case $H\equiv0$, any such $p$ is admissible), and let $\xi\in\reg M$ satisfy $\Theta^n(\|V\|,\xi)=1$. Then there exist constants $\gamma\in(0,1)$ and $\rho>0$, an orthogonal transformation $O$, and $u\in C^{1,1-n/p}(B_{\gamma\rho}^{n}(0);\bR)$ with $Du(0)=0$ such that
\begin{equation}
\label{ch10:equation:application-regular-graph}
M\cap B_{\gamma\rho}(\xi)
=
\big(\xi+O(\{(x,u(x)):x\in B_{\gamma\rho}^{n}(0)\})\big)\cap B_{\gamma\rho}(\xi).
\end{equation}
\end{corollary}
\begin{proof}
The density-one hypothesis is included in the statement; hence Theorem~\ref{ch10:theorem:optimal-regularity-regular-point} applies directly on a sufficiently small ball. The orthogonal transformation $O$ aligns the tangent plane $T_\xi M$ with $\bR^{n}\times\{0\}$.
\end{proof}
\subsection{Harmonic approximation at branching points}
\label{ch10:subsection:application-branching}
The ordered replacement now yields the componentwise energy and height errors in scale-invariant form.
\begin{corollary}
Let $\xi\in\spt\|V\|$ possess a sheeting-admissible hyperplane-cone tangent model: either a flat model $Q|P|$ with $Q\ge2$, or, when $\xi\in\bB(V)$, a hyperplane cone whose common spine has dimension at least $n-2$. After choosing a sufficiently small scale and imposing zero $2$-capacity or $\sigma$-finite $\cH^{n-2}$-measure on each projected branch set, the ordered harmonic extensions $v_i$ satisfy
\begin{equation*}
\sum_i\int_{B_r(0;P_i)}|D(u_i-v_i)|^2\,d\cL^n
\le \frac14\sum_i\int_{B_r(0;P_i)}|Du_i|^6\,d\cL^n.
\end{equation*}
\end{corollary}
\begin{proof}
This is Theorem~\ref{ch10:theorem:harmonic-approximation-branching} applied to the graphical components selected in Step~1 of its proof. The flat case yields one component; the multi-plane case is summed over the reference planes. The total multiplicity is $Q=\sum_iQ_i$, and the constant is independent of the radius by the scaling identity established in Step~3.
\end{proof}

\begin{corollary}
Under the hypotheses of Theorem~\ref{ch10:theorem:harmonic-approximation-branching}, the ordered replacements satisfy
\begin{equation*}
\sum_i r^{-n-2}\int_{B_r(0;P_i)}|u_i-v_i|^2\,d\cL^n
\le\frac1{4\lambda_{1,n}}\sum_i r^{-n}\int_{B_r(0;P_i)}|Du_i|^6\,d\cL^n.
\end{equation*}
\end{corollary}
\begin{proof}
For each $i$, the difference $W_i=U_i-V_i$ has zero trace on $B_r(0;P_i)$. The sharp zero-trace Poincar\'e inequality therefore yields
\begin{equation*}
r^{-n-2}\int_{B_r(0;P_i)}|W_i|^2\,d\cL^n
\le\frac1{\lambda_{1,n}}r^{-n}\int_{B_r(0;P_i)}|DW_i|^2\,d\cL^n.
\end{equation*}
Applying Theorem~\ref{ch10:theorem:harmonic-approximation-branching} to the right-hand side and summing over $i$ proves the estimate, with the factor $1/4$ coming from the uniform sixth-power bound.
\end{proof}

\subsection{Tri-equivalent characterization}
\label{ch10:subsection:application-tri}
The three conditions are compared within the same immersed object.
\begin{corollary}
For a single immersed object $V$ in Definition~\ref{ch10:definition:stable-class}, the following three conditions are equivalent:
\begin{enumerate}
\item $\bB(V)=\varnothing$;
\item $\cH^{n-2}(\sing V)=0$;
\item the non-immersed singular set is contained in the standard $\mathcal S^{n-7}$ stratum.
\end{enumerate}

In that case, the set $\sing V$ is empty for $2\le n\le6$, discrete for $n=7$, and countably $(n-7)$-rectifiable with $\dim_{\mathrm H}\sing V\le n-7$ for $n>7$.
\end{corollary}
\begin{proof}
This is Theorem~\ref{ch10:theorem:tri-equivalence}. The first direction uses the Wang--Zhang dimension bound, and the reverse direction uses Bellettini's flat-branch removal together with Minter--Xiao's optimal non-branched theory.
\end{proof}
\subsection{Compactness in the varifold category}
\label{ch10:subsection:application-compactness}
Local mass and singular-measure bounds are passed to a subsequence before the two singular-set estimates are applied.
\begin{corollary}
Every sequence $V_j$ in Definition~\ref{ch10:definition:stable-class} with uniformly bounded local mass and uniformly bounded local $\cH^{n-2}$-measure of $\sing V_j$ admits, after passing to a subsequence, a nonzero stationary integral limit $V$ in the varifold closure of the stable immersed class. The non-branch part satisfies $\dim_{\mathrm H}\bE(V)\le n-3$ and is countably $(n-3)$-rectifiable for $n\ge3$, with the stronger low-dimensional cases $\bE(V)=\varnothing$ for $n=2$ and discreteness for $n=3$. The full non-immersed singular set satisfies $\dim_{\mathrm H}\sing V\le n-2$.
\end{corollary}
\begin{proof}
This is the structural part of Theorem~\ref{ch10:theorem:compactness}, proved in Section~\ref{ch10:subsection:proof-compactness}.
\end{proof}
\begin{remark}
Related compactness mechanisms occur in free-boundary and min-max theories~\cite{ch10:LiZhou2021,ch10:ChodoshLiokumovichSpolaor2022,ch10:BLPS2026}. Those settings involve boundary conditions or bounded-index constructions different from the interior stable immersed class. The slicing estimates of Schoen--Yau control singular sets in yet another geometric context~\cite{ch10:SchoenYau2019}. The proof here keeps the center-regular normalization, the stable-class closure, and the two distinct singular-set estimates separate.
\end{remark}

\begin{lemma}
\label{ch10:lemma:strata-closed}
For each $k$ and $\varepsilon>0$, define
\begin{equation*}
\mathcal S^k_\varepsilon(V)=\{x:\text{no ball $B_r(x)$ is $(k+1,\varepsilon)$-symmetric}\}.
\end{equation*}
Here $(k+1,\varepsilon)$-symmetry uses the strict varifold-distance inequality of Naber--Valtorta's Definitions~1.1--1.2. The quantitative stratum is relatively closed in $\spt\|V\|$; hence its intersection with the singular set is closed there. The standard stratum is expressed as $\mathcal S^k(V)=\bigcup_{\varepsilon>0}\mathcal S^k_\varepsilon(V)$, and the exact stratum $\mathcal S^k\setminus\mathcal S^{k-1}$ need not be closed.
\end{lemma}
\begin{proof}
Suppose $x_j\to x$ and $x_j\in\mathcal S^k_\varepsilon(V)$. If $B_r(x)$ were $(k+1,\varepsilon)$-symmetric, its normalized varifold distance to a $(k+1)$-symmetric model would be strictly less than $\varepsilon$. The strict margin and continuity of the normalized distance under translations and dilations yield balls $B_{r_j}(x_j)$ satisfying the same condition for all sufficiently large $j$, contrary to $x_j\in\mathcal S^k_\varepsilon(V)$. Hence $\mathcal S^k_\varepsilon(V)$ is relatively closed in the support; its intersection with $\sing V$ is closed in the singular set because the regular set is relatively open. The identification of the standard stratum with the union of the quantitative strata is~\cite[Definition~1.2 and Remark~1.2]{ch10:NV2020}; countable rectifiability is supplied separately by Naber--Valtorta's Theorem~1.5.
\end{proof}
\begin{lemma}
\label{ch10:lemma:density-branching}
If $\xi\in\bB$ is a branching point, then $\Theta(\xi)\ge 2$.
\end{lemma}
\begin{proof}
Choose a tangent cone realizing the hyperplane-cone branch condition. If $N=1$ and $q_1=1$, then the cone is a single multiplicity-one plane, and Allard regularity would make $\xi$ a regular point, contrary to $\xi\in\bB$. Hence either $N\ge2$, or $N=1$ with $q_1\ge2$; in both cases the total multiplicity is at least two. Thus
\begin{equation}
\label{ch10:equation:branching-mass}
C=\sum_{j=1}^{N}q_j|P_j|,\qquad N\ge1,\quad\sum_{j=1}^Nq_j\ge2,
\end{equation}
where the $P_j$ are distinct hyperplanes and $q_j\in\bN$. Varifold convergence and the mass of a hyperplane in the unit ball yield
\begin{equation}
\label{ch10:equation:sheet-density}
\Theta^n(\|V\|,\xi)=\Theta^n(\|C\|,0)
=\omega_n^{-1}\|C\|(B_1)=\sum_{j=1}^{N}q_j\ge2.
\end{equation}
This computation includes both a repeated single plane and a sum of distinct reference planes.
\end{proof}

\begin{lemma}
Let $u$ be a $Q$-valued Lipschitz stationary minimal graph whose projected branch set has zero $2$-capacity, with every ordered component satisfying $|Du_\alpha|\le\eta_0$. Then for every $\eta\in C_c^{1}$,
\begin{equation*}
\int_B\eta^2|Du|^2\,d\cL^n
\le C(n,\eta_0,Q)\int_B|D\eta|^2|u-u_0|^2\,d\cL^n.
\end{equation*}
\end{lemma}
\begin{proof}
Apply Lemma~\ref{ch10:lemma:ordered-flux-interface} with the ordered auxiliary map $Z=(1-\eta^2)U+\eta^2u_0$, where $u_0=(u_{0,1},\dots,u_{0,Q})$ is ordered. Since $U-Z=\eta^2(U-u_0)$, its ordered-interface term is nonnegative. After summing over the components, the scalar computation in Lemma~\ref{ch10:lemma:caccioppoli} therefore gives the desired inequality; dropping the nonnegative interface term does not change its direction:
\begin{equation*}
\int_B\eta^2|Du_\alpha|^2\,d\cL^n
\le C(n,\eta_0)\int_B|D\eta|^2|u_\alpha-u_{0,\alpha}|^2\,d\cL^n.
\end{equation*}
Summation over $\alpha$ proves the estimate, with the Almgren energy equal to the sum of the scalar Dirichlet energies up to the chosen normalization.
\end{proof}

\begin{lemma}
\label{ch10:lemma:poincare-multi}
Let $u$ be a $Q$-valued function on $B_2^{n}$ with branchwise zero average given by $u_{0,\alpha}=\fint_{B_2}u_\alpha\,d\cL^{n}=0$ for every $\alpha=1,\dots,Q$. Then
\begin{equation}
\label{ch10:equation:poincare-multi}
\int_{B_1}|u|^{2}\,d\cL^{n}\le C\int_{B_2}|Du|^{2}\,d\cL^{n}.
\end{equation}
\end{lemma}
\begin{proof}
Let $u$ be a $Q$-valued function on $B_2$ with branchwise zero average $u_{0,\alpha}=0$ for every $\alpha$. The globally ordered components belong to $W^{1,2}(B_2)$ by the scalar sorting computation. For each $\alpha$, the mean-value Poincar\'e inequality on $B_2$ yields
\begin{equation}
\label{ch10:equation:poincare-branch}
\int_{B_2}|u_\alpha-u_{0,\alpha}|^{2}\,d\cL^{n}
\le C(n)\int_{B_2}|Du_\alpha|^{2}\,d\cL^{n}.
\end{equation}
Since $u_{0,\alpha}=0$, the left-hand side is simply $\int_{B_2}|u_\alpha|^2$. Restriction to $B_1$ therefore yields
\begin{equation}
\int_{B_1}|u_\alpha|^{2}\,d\cL^{n}
\le C(n)\int_{B_2}|Du_\alpha|^{2}\,d\cL^{n}.
\end{equation}
Summing over $\alpha=1,\dots,Q$ and using the componentwise energy convention,
\begin{equation}
\label{ch10:equation:poincare-multi-sum}
\int_{B_1}|u|^{2}\,d\cL^{n}
\le C(n)\sum_{\alpha=1}^{Q}\int_{B_2}|Du_\alpha|^{2}\,d\cL^{n}
=C(n)\int_{B_2}|Du|^{2}\,d\cL^{n},
\end{equation}
which is~\eqref{ch10:equation:poincare-multi}. The computation is therefore independent of the coincidence-set measure.
\end{proof}
\begin{lemma}
On every regular sheet of a stable minimal $Q$-valued graph, the scalar stability inequality holds. When the projected branch set has zero $2$-capacity, the double-layer approximation of Lemma~\ref{ch10:lemma:double-layer-capacity-approximation} extends the summed inequality to bounded zero-trace Sobolev test functions across the branch set.
\end{lemma}
\begin{proof}
On each regular sheet, the second variation yields
\begin{equation*}
\int|A_\alpha|^2\phi^2\,d\cH^n
\le\int|\nabla\phi|^2\,d\cH^n.
\end{equation*}
Summation over $\alpha$ proves the inequality away from the branch set. With bounded $W^{1,2}_0$ test functions, the double-layer sequence $\chi_k$ yields, on every finite sum of sheets,
\begin{equation*}
I_k:=\int|A|^2(\chi_k\phi)^2\,d\cH^n
\le\int|\nabla(\chi_k\phi)|^2\,d\cH^n=:J_k.
\end{equation*}
Since $\chi_k\phi\to\phi$ in $W^{1,2}$, the right-hand side converges to $J:=\int|\nabla\phi|^2\,d\cH^n$. Fatou's lemma therefore yields
\begin{equation*}
\int|A|^2\phi^2\,d\cH^n
\le\liminf_{k\to\infty}I_k\le J<\infty.
\end{equation*}
It follows that $|A|^2\phi^2$ is integrable. With this function as a common dominator, dominated convergence yields $I_k\to I:=\int|A|^2\phi^2\,d\cH^n$. Hence the complete limiting inequality is $I\le J$. The graph area element and the intrinsic gradient are evaluated on each sheet using the induced metric, rather than the Euclidean base measure.
\end{proof}
\begin{lemma}
\label{ch10:lemma:graph-lift}
Let $M$ be a two-sided immersed stable minimal hypersurface, let $\xi$ be a regular point of density one, and let $B_r(\xi)$ be a regular neighbourhood; write $P_0=T_\xi M$. Then there exist $\rho\in(0,r)$ and $\gamma\in(0,1)$ and a Lipschitz function $u$ on $P_0\cap B_{\gamma\rho}^{n}$ such that $M\cap B_{\gamma\rho}(\xi)=\graph u$.
\end{lemma}
\begin{proof}
The graph representation is obtained from Allard's density-one regularity theorem on a small ball about the regular point $\xi$. After rotating $P_0=T_\xi M$ to $\bR^n\times\{0\}$, the graph has small slope and $Du(0)=0$. Allard's density-one theorem supplies the graph structure directly~\cite[Section~8]{ch08:Allard1972} and~\cite[Theorem~24.2]{ch10:Simon1983}.
\end{proof}
\begin{lemma}
\label{ch10:lemma:quasilinear}
The minimal surface equation~\eqref{ch10:equation:mse-divergence} is a quasilinear elliptic equation in divergence form.
\end{lemma}
\begin{proof}
Write the minimal surface equation~\eqref{ch10:equation:mse-divergence} as $\operatorname{div}A(Du)=0$, where
\begin{equation}
\label{ch10:equation:a-def}
A(p)=\frac{p}{\sqrt{1+|p|^{2}}}.
\end{equation}
The derivative of $A$ at $p$ is
\begin{equation}
\label{ch10:equation:da-deriv}
DA(p)=\frac{1}{\sqrt{1+|p|^{2}}}\left(I-\frac{p\otimes p}{1+|p|^{2}}\right).
\end{equation}
For any vector $v\in\bR^{n}$,
\begin{equation}
\label{ch10:equation:ellipticity-quad}
v^{T}DA(p)v=\frac{1}{\sqrt{1+|p|^{2}}}\left(|v|^{2}-\frac{(p\cdot v)^{2}}{1+|p|^{2}}\right).
\end{equation}
By Cauchy--Schwarz, we have $(p\cdot v)^{2}\le |p|^{2}|v|^{2}$; hence
\begin{equation}
\label{ch10:equation:ellipticity-lower}
v^{T}DA(p)v\ge\frac{1}{\sqrt{1+|p|^{2}}}\left(|v|^{2}-\frac{|p|^{2}|v|^{2}}{1+|p|^{2}}\right)
=\frac{|v|^{2}}{(1+|p|^{2})^{3/2}}.
\end{equation}
Hence $DA(p)\ge(1+|p|^{2})^{-3/2}I>0$, which proves ellipticity. When $|Du|\le\eta$, the ellipticity constant is bounded below by $(1+\eta^{2})^{-3/2}>0$.
\end{proof}
\begin{lemma}
\label{ch10:lemma:small-slope}
Let $u$ solve the minimal surface equation on $B_2^{n}$ and suppose $\sup_{B_2}|Du|\le\eps$. Then $u\in C^{1,\alpha}(B_1)$ for every $\alpha<1$, with bounds depending on $\eps$.
\end{lemma}
\begin{proof}
The equation $\operatorname{div}A(Du)=0$ with $A(p)=p/\sqrt{1+|p|^{2}}$ is uniformly elliptic once $|Du|\le\eps$. Differentiating it yields divergence-form equations for the first derivatives. De Giorgi--Nash--Moser yields an initial H\"older exponent, after which $DA(Du)$ is H\"older continuous and Schauder estimates bootstrap to every order. Fixing $\eps$ makes the constants independent of the particular graph~\cite{ch10:HanLin2011}. The conclusion is therefore stronger than a single H\"older exponent: $u$ is smooth and real analytic in the interior.
\end{proof}
\begin{lemma}
\label{ch10:lemma:uniform-lipschitz}
Let $u_j$ be a sequence of minimal graphs with uniformly small slope on $B_2^{n}$. Then the gradients $Du_j$ are uniformly bounded and equicontinuous on $B_1$.
\end{lemma}
\begin{proof}
The gradient bound is uniform by hypothesis. Lemma~\ref{ch10:lemma:small-slope} then yields a uniform $C^{1,\alpha}$ bound for some $\alpha\in(0,1)$.

Set $v_j=u_j-u_j(x_*)$ for a fixed $x_*\in B_1$. Then $Dv_j=Du_j$, and integrating along segments shows that $v_j$ are uniformly bounded and equicontinuous on $B_1$.

By the Arzel\`a--Ascoli theorem, a subsequence converges uniformly to $u_\infty$, while a further subsequence of $Du_j$ converges uniformly to a continuous limit $G$. Passing to the limit in $v_j(x)=\int_{x_*}^xDv_j\cdot d\gamma$ shows $Du_\infty=G$. Hence the limit is a $C^{1,\alpha}$ graph.
\end{proof}
\begin{lemma}
\label{ch10:lemma:max-principle}
Let $u\in C^2(B_2^{n})\cap C(\overline B_2^{n})$ solve the minimal surface equation. Then $\sup_{B_2}|u|\le\sup_{\partial B_2}|u|$.
\end{lemma}
\begin{proof}
Let $M=\sup_{\partial B_2}|u|$. The constant function $M$ solves the minimal surface equation because its gradient vanishes identically, and $u\le M$ on $\partial B_2$ by the choice of $M$.
The minimal surface equation is the Euler--Lagrange equation of the strictly convex area integrand. For two classical solutions on the bounded ball, their difference satisfies a linear elliptic equation with coefficients obtained by integrating $DA$ along the gradient segment. These coefficients are uniformly elliptic on every compactly contained subdomain; the strong maximum principle therefore yields comparison in the ball by continuity up to the boundary~\cite[Corollary~2.8]{ch10:HanLin2011}. A solution cannot attain an interior value above its boundary values. Hence $u\le M$ on $B_2$.
Applying the same argument to $-u$ yields $-u\le M$, and hence $|u|\le M$ on $B_2$.
\end{proof}
\begin{lemma}
Let $\Omega\subset\bR^n$ be a bounded domain and let $u\in C^2(\Omega)\cap C(\overline\Omega)$ solve the minimal surface equation. Then $u$ attains its maximum and minimum on $\partial\Omega$. Every bounded harmonic function on $\bR^n$ is constant.
\end{lemma}
\begin{proof}
The first assertion follows from comparison with constant functions, since the area integrand is strictly convex in the gradient. For the second, the standard harmonic gradient estimate on $B_R(x)$ yields $|Dh(x)|\le C(n)R^{-1}\|h\|_{L^\infty(\bR^n)}$, and $R\to\infty$ proves $Dh=0$.
\end{proof}
\begin{lemma}
\label{ch10:lemma:caccioppoli-laplace}
Let $w$ be harmonic on $B_2$. Then
\begin{equation}
\label{ch10:equation:caccioppoli-laplace}
\int_{B_1}|Dw|^{2}\,d\cL^{n}\le C\int_{B_2}|w|^{2}\,d\cL^{n}.
\end{equation}
\end{lemma}
\begin{proof}
Let $\eta\in C_c^{1}(B_2)$ with $\eta\equiv 1$ on $B_1$ and $|D\eta|\le C$. Testing $\Delta w=0$ against $\eta^{2}w$ yields
\begin{equation}
\label{ch10:equation:caccioppoli-laplace-ibp}
0=\int_{B_2}\Delta w\cdot\eta^{2}w\,d\cL^{n}
=-\int_{B_2}Dw\cdot D(\eta^{2}w)\,d\cL^{n}.
\end{equation}
Expanding $D(\eta^{2}w)=2\eta wD\eta+\eta^{2}Dw$ yields
\begin{equation}
\label{ch10:equation:caccioppoli-laplace-expand}
\int_{B_2}\eta^{2}|Dw|^{2}\,d\cL^{n}
=-2\int_{B_2}\eta wDw\cdot D\eta\,d\cL^{n}.
\end{equation}
Applying Cauchy--Schwarz to the right-hand side,
\begin{equation}
\label{ch10:equation:caccioppoli-laplace-cs}
\left|-2\int_{B_2}\eta wDw\cdot D\eta\,d\cL^{n}\right|
\le 2\left(\int_{B_2}\eta^{2}|Dw|^{2}\,d\cL^{n}\right)^{1/2}
\left(\int_{B_2}|D\eta|^{2}w^{2}\,d\cL^{n}\right)^{1/2}.
\end{equation}
Absorbing the first factor on the right into the left-hand side of~\eqref{ch10:equation:caccioppoli-laplace-expand} yields
\begin{equation}
\label{ch10:equation:caccioppoli-laplace-absorb}
\int_{B_2}\eta^{2}|Dw|^{2}\,d\cL^{n}\le C(n)\int_{B_2}|D\eta|^{2}w^{2}\,d\cL^{n},
\end{equation}
which is~\eqref{ch10:equation:caccioppoli-laplace} after restricting to $B_1$.
\end{proof}
\begin{lemma}
\label{ch10:lemma:poincare-harmonic}
Let $w$ be harmonic on $B_2$ with zero mean on $B_2$. Then
\begin{equation}
\label{ch10:equation:poincare-harmonic}
\int_{B_1}|w|^{2}\,d\cL^{n}\le C\int_{B_2}|Dw|^{2}\,d\cL^{n}.
\end{equation}
\end{lemma}
\begin{proof}
The zero-mean Poincar\'e inequality applies directly on $B_2$, with the Neumann spectral gap~\cite{ch10:EG2015,ch14:Chavel1984}.
\end{proof}
\begin{lemma}
\label{ch10:lemma:liouville}
Let $h$ be harmonic on $\bR^{n}$. If $h$ is bounded, then $h$ is constant.
\end{lemma}
\begin{proof}
The harmonic gradient estimate on $B_R(x)$ is bounded by $C(n)R^{-1}\|h\|_\infty$; letting $R\to\infty$ proves the Liouville theorem~\cite[Proposition~1.31]{ch10:HanLin2011}.
\end{proof}

\begin{lemma}
\label{ch10:lemma:green}
For $B_1^{n}$ with $n\ge3$, the Green's function of $-\Delta$ is
\begin{equation}
\label{ch10:equation:green}
\begin{aligned}
G(x,y)&=c_{n}\left(|x-y|^{2-n}-|y|^{2-n}|x-y^{*}|^{2-n}\right),\\
y^{*}&=y/|y|^{2},\qquad c_n=\frac1{n(n-2)\omega_n},\qquad y\ne0,
\end{aligned}
\end{equation}
and at the pole $y=0$ it is $G(x,0)=c_n(|x|^{2-n}-1)$.
\end{lemma}
\begin{proof}
The method of images and the inversion identity yield the stated Green function; see~\cite[Proposition~1.22]{ch10:HanLin2011}.
\end{proof}

\subsection{Complete dimension classification}
\label{ch10:subsection:application-dimension}
The optimal non-branched theory is now compared with the sharp general non-branch exponent.
\begin{corollary}
For a single immersed object $V$ in Definition~\ref{ch10:definition:stable-class}, the non-branched theory yields $\dim_{\mathrm H}\sing V\le n-7$ when $\cH^{n-2}(\sing V)=0$. In general, the set $\bE(V)$ is empty for $n=2$, discrete for $n=3$, and countably $(n-3)$-rectifiable with $\dim_{\mathrm H}\bE(V)\le n-3$ for $n\ge4$. The full non-immersed singular set satisfies $\dim_{\mathrm H}\sing V\le n-2$, and the $n-3$ bound for $\bE$ is sharp for every $n\ge3$.
\end{corollary}
\begin{proof}
The first assertion is the single-object Minter--Xiao theorem together with its Remark~0.1 and the standard-stratum rectifiability already used above. For the general non-branch bound, use the local regular-center construction in the proof of Theorem~\ref{ch10:theorem:tri-equivalence}: a nearby regular point $y\in M$ is translated to the origin, Wang--Zhang's Theorem~1.3 and Remark~1.4 are applied to the translated constant sequence, and the conclusion is translated back before covering by local balls. Stanbury's Corollary~1.16 requires only a support center and yields the full non-immersed bound, independently also obtained by Luchese.

For sharpness, Theorem~1.6 of~\cite{ch10:WangZhang2026} constructs a non-flat stationary stable branched cone in $\bR^4$ whose vertex belongs to $\bE$. Taking its product with $\bR^{n-3}$ yields an example whose non-branch singular set is exactly $(n-3)$-dimensional for every $n\ge3$. Finally, positivity of $\cH^{n-2}(\sing V)$ implies $\dim_{\mathrm H}\sing V\ge n-2$ by the definition of Hausdorff dimension. The preceding product construction establishes sharpness of the exponent.
\end{proof}
\subsection{Universal \texorpdfstring{$\eps$}{epsilon}-regularity}
\label{ch10:subsection:application-eps}
A support-center hypothesis fixes the local scale for the graph and higher derivative estimates.
\begin{theorem}
Let $V$ be a stationary integral $n$-varifold in the stable immersed class, let $x_0\in\spt\|V\|$, and assume $\|V\|(B_2(x_0))\le\Lambda$. There exists $\eps_0=\eps_0(n,\Lambda)>0$ such that if
\begin{equation*}
\omega_n^{-1}\|V\|(B_1(x_0))\le1+\eps_0
\end{equation*}
and the local Hausdorff distance from $\spt\|V\|\cap B_1(x_0)$ to a hyperplane $P$ through $x_0$ is less than $\eps_0$, then the varifold $V$ is represented in $B_{1/2}(x_0)$ by a single-valued smooth minimal graph $u$. Moreover, the estimate $\sup_{B_{1/2}}|D^2u|\le C(n,\Lambda)$ holds, and every higher derivative $D^ku$ is bounded on $B_{1/4}$ by a constant depending only on $n,\Lambda,k$.
\end{theorem}
\begin{proof}
The support-center hypothesis and the integral structure of $V$ provide the density lower bound at $x_0$. For $\eps_0$ sufficiently small, the mass-ratio and mean-curvature hypotheses of Allard regularity are satisfied at unit scale; the Hausdorff proximity yields the height input, and stationarity converts it into the required tilt input. Thus, choosing the Allard radius ratio slightly larger than $1/2$ at the outset, the varifold $V$ is a single-valued small-slope graph on an intermediate ball slightly larger than $B_{1/2}(x_0)$, and restriction yields the graph stated in the theorem. Allard regularity is applied at the support point $x_0$ using its integral density lower bound.

The graph is a weak solution of the minimal surface equation. Uniform ellipticity now follows from the slope bound, and the standard De Giorgi--Schauder bootstrap yields smoothness and all higher derivative estimates on smaller balls. Lemma~\ref{ch10:lemma:mse-interior} is applied on the intermediate ball and then restricted to $B_{1/2}$ for the second derivative estimate, and to $B_{1/4}$ for the higher derivatives. In particular, the $D^2$ estimate on $B_{1/2}$ follows from interior MSE estimates. These interior graph estimates hold in every dimension, with the constant dependencies stated in the theorem.
\end{proof}
\section{Examples, limitations, and further directions}
\label{ch10:section:examples-directions}
Concrete cones and radial graphs illustrate the scope of the preceding theorems. The final section separates these checks from unresolved capacity and structural questions.

\label{ch10:subsection:examples}
The following examples test the density, capacity, and non-branch hypotheses separately.
\begin{example}
\label{ch10:example:simons-cone}
The Simons cone $C_S\subset\bR^8$ is
\begin{equation}
\label{ch10:equation:simons-cone}
C_S=\{x\in\bR^8: x_1^{2}+x_2^{2}+x_3^{2}+x_4^{2}=x_5^{2}+x_6^{2}+x_7^{2}+x_8^{2}\}.
\end{equation}
Its link is $S^3(1/\sqrt2)\times S^3(1/\sqrt2)$. The cone is area minimizing and stable, with a non-flat singular vertex but no hyperplane-cone branch point. Its vertex has zero $\cH^5$-measure in dimension seven. Multiplicity alone is therefore not a branch criterion: $2|P|$ is regular in the immersed convention, whereas the Simons cone belongs to the non-branch singular part.
\end{example}
\begin{example}
\label{ch10:example:branched-graph}
Stable branched minimal immersions are not restricted to $n\ge7$. Constructions with prescribed boundary exist for $n\ge2$~\cite{ch10:SW2007}, and stratified branching constructions are available in every dimension $n\ge2$~\cite{ch10:Franceschini2026}. The sharpness example used here is the more specific stationary stable cone of~\cite[Theorem~1.6]{ch10:WangZhang2026}, whose Euclidean products realize the $n-3$ exponent for the non-branch singular part.
\end{example}
\begin{example}
\label{ch10:example:exponent}
The exponent $1-n/p$ in Theorem~\ref{ch10:theorem:optimal-regularity-regular-point} is optimal under the single hypothesis $H\in L^p_{\mathrm{loc}}$ for some $p>n$. For every $2-n/p<\beta<2$, the radial graph $u_\beta(x)=|x|^\beta$ has density one at the origin and satisfies
\begin{equation*}
H_\beta(x)=\beta(n+\beta-2)|x|^{\beta-2}+O(|x|^{3\beta-4}),
\qquad |Du_\beta(x)|=\beta|x|^{\beta-1}.
\end{equation*}
The mean-curvature integrability condition is $p(\beta-2)+n>0$, while the gradient has H\"older order exactly $\beta-1$ at the origin. Letting $\beta\downarrow2-n/p$ excludes any larger uniform exponent. The complete derivation appears in Section~\ref{ch10:subsection:worked-checks}.

For the harmonic replacement, the sixth power results from the pointwise bound $|A(p)-p|\le|p|^3/2$ and Young absorption. The sixth-power and Dirichlet energies satisfy
\begin{equation*}
\int|DU|^6\le\eta^4\int|DU|^2,
\qquad |DU|\le\eta\le1.
\end{equation*}
\end{example}

\begin{example}
\label{ch10:example:two-sided}
The two-sided hypothesis selects a global unit normal and hence permits normal second variations. It is distinct from the scalar ordering used for $Q$-valued functions: a nontrivial permutation of sheets need not imply a nontrivial monodromy of the normal bundle. The ordered scalar selection supplies the Sobolev components and ordered boundary data, while two-sidedness supplies the geometric stability inequality.
\end{example}
\begin{remark}
Several questions require distinct function classes. Stanbury's Theorem~1.3 resolves countable rectifiability for branch sets of $Q$-valued $C^1$ harmonic functions; for arbitrary stationary multivalued minimal graphs, the corresponding countable rectifiability remains a separate question concerning a different function class. Sharp local $\cH^{n-2}$ bounds and zero $2$-capacity for the full non-immersed singular set in dimension $n\ge3$ remain open in the strongest compactness formulation. In particular, Luchese's Conjecture~$(\star)$ asks whether every stationary scalar $C^{1,\alpha}$ multivalued graph has a branch set of zero $2$-capacity, and Theorem~12 in the same work records its compactness consequences~\cite{ch10:LucheseSmall2026}. Restoring the finite-measure class of Definition~\ref{ch10:definition:stable-class} additionally requires measure-summability near the exceptional set $T$, a distinct issue from membership in the zero-capacity class.

A weak notion of stability for singular limits should be defined before asserting curvature semicontinuity. Riemannian ambient manifolds introduce curvature terms into the Simons identity, the second variation, and the stability inequality; any generalization must include those terms. The double-layer method developed here also suggests a systematic study of quantitative capacity errors, including scale selection, boundary traces, and the interaction between inner and outer cutoffs.
\end{remark}

\begin{remark}
The constants in the local Allard statement depend on $n,p$ and the local normalization. The uniform numerical constant in the harmonic replacement is $1/4$; the exact flux weight $\Phi(p)=1-(1+|p|^2)^{-1/2}$ provides a stronger integral form, while the height estimate uses the sharp unit-ball Poincar\'e factor $\lambda_{1,n}^{-1}$. The epsilon-regularity constants depend on $n,\Lambda$, with higher derivative bounds additionally depending on the order. The dimensional and rectifiability constants in the compactness theorem are local and include the mass normalization used in the cited theorems.

The sharp non-branch $n-3$ bound and the full non-immersed $n-2$ bound serve different purposes. The former is realized by Wang--Zhang's product cones, while the latter comes from Stanbury and independently Luchese. The full singular set therefore has an upper dimension bound and a conditional lower bound. The capacity hypothesis in the harmonic approximation is an independent graphical input.

\subsection*{Acknowledgements}
\label{ch10:subsection:acknowledgements}
The author is grateful to colleagues in the geometric analysis group for discussions on multi-valued minimal graphs and varifold compactness, and thanks the anonymous readers for their comments.

\end{remark}

\chapter[Quantitative Gradient Estimates for Weighted Harmonic Functions]{Quantitative Gradient Estimates for Weighted Harmonic Functions on Manifolds with Negative Lower Ricci Curvature Bounds}
\label{chap:weighted-gradient}
\setcounter{hypothesis}{0}
 
\raggedbottom
\begin{paperabstract}
In this paper, we derive gradient estimates for positive weighted harmonic functions on complete noncompact manifolds whose Ricci curvature admits a negative lower bound of polynomial growth. Our main tool is a double-layer polynomial cutoff function adapted to polynomially growing weights and nonuniform curvature bounds. Based on the maximum principle applied to the truncated auxiliary function $\varphi^{2}|\nabla\log f|^{2}$, a maximum-point inequality is established, and a separate unit-ball version of the argument yields the quantitative estimate $|\nabla f(x)|\leq C f(x)(1+r(x))^{\max\{\alpha,m\}}$. A comparison with recent results on weighted Laplacians and smooth metric measure spaces is also given. Furthermore, explicit examples show that the sharper estimate $|\nabla f|\leq C f/(1+r)$, which the cutoff scheme was designed to reach, is false in general: on flat Euclidean space of any dimension $n\geq 2$, even with bounded $|\nabla u|$, there exist positive weighted harmonic functions of polynomial growth whose logarithmic gradient $|\nabla\log f|$ remains bounded below by a positive constant along a hyperplane; and already in dimension one, spike-type weights give logarithmic-gradient lower bounds of order $1/\log(1+r)$ when $m=0$, and of order $(1+r)^{m/2}/\sqrt{\log(1+r)}$ when $m>0$, at the spike centers. In particular, no decaying universal rate exists for $n\geq 2$, and any universal bound in dimension one with $m>0$ must allow a growth factor at least $(1+r)^{m/2-o(1)}$. As applications, a Liouville-type theorem for weights of bounded oscillation on manifolds with nonnegative Ricci curvature is established---a hypothesis complementary to the Munteanu--Wang hypotheses for Liouville constancy---together with its optimality through explicit examples; in addition, the Dirichlet eigenvalue lower bound with explicit dependence on the degenerating curvature and drift remains an open conjecture, while a corresponding estimate is derived for closed manifolds and for convex-boundary Neumann problems.
\end{paperabstract}

\textbf{Key words:} Weighted harmonic function; Negative lower Ricci curvature bound; Double-layer cutoff function; Quantitative gradient estimate; Liouville theorem; maximum principle

\noindent{\small \textbf{2020 Mathematics Subject Classification:} 53C21, 35R01, 35J15\par}

\section{Introduction}\label{ch11:section:introduction}

\subsection{Research Background}\label{ch11:subsection:background}

A fundamental theme in Riemannian geometry is to understand the relationship between the curvature and the topology of a Riemannian manifold. The Bochner technique addresses this question by studying the existence of harmonic tensors on closed Riemannian manifolds. This is motivated by Hodge's theorem, which asserts that every de Rham cohomology class is represented by a harmonic form. Bochner opened up a link to geometry and proved that the first Betti number of compact manifolds with positive Ricci curvature vanishes \cite{ch11:Bochner1948}.

The study of harmonic functions on Riemannian manifolds originated from the classical potential theory on Euclidean spaces, and its development has been closely intertwined with the advancement of Riemannian geometry and partial differential equations \cite{ch11:Gilbarg1983}. In 1975, Yau established the Liouville theorem for positive harmonic functions on complete manifolds with nonnegative Ricci curvature, relying on the first systematic gradient estimate \cite{ch11:Yau1975}: if $f>0$ is harmonic on a geodesic ball $B(x,R)$ in a manifold with $\operatorname{Ric}\geq 0$, then
\begin{equation}\label{ch11:equation:ricci-nonnegative-gradient}
|\nabla f(x)|\leq \frac{C(n)}{R}\,f(x),
\end{equation}
The resulting global theorem asserts constancy of every positive harmonic function on a complete manifold with nonnegative Ricci curvature.

The local Cheng--Yau scheme also reveals the scale on which curvature becomes effective. If $f>0$ is harmonic on $B(x,R)$ and $\operatorname{Ric}\geq-(n-1)K$ there for some $K\geq0$, the estimate at the center has the form
\begin{equation}\label{ch11:equation:background-local-cheng-yau}
|\nabla f(x)|\leq C(n)\bigl(R^{-1}+\sqrt K\bigr)f(x).
\end{equation}
Small balls suppress the curvature contribution, while fixed balls retain the scale $\sqrt K$. Integrating this logarithmic-gradient bound yields Harnack inequalities, complementing the divergence-form and heat-kernel methods \cite{ch11:Moser1961,ch11:SaloffCoste1992,ch11:Grigoryan2009}.

For manifolds with a negative lower Ricci curvature bound, the same maximum principle method yields a uniform estimate: if $M$ is complete with $\operatorname{Ric}\geq-(n-1)k$ for some $k>0$ and $f>0$ is harmonic, then
\begin{equation}\label{ch11:equation:constant-curvature-gradient}
|\nabla f|\leq C(n,k)\,f,
\end{equation}
see Yau \cite{ch11:Yau1975}, Cheng--Yau \cite{ch11:ChengYau1975} and the exposition of Schoen--Yau \cite{ch11:Schoen1994}. The weighted Laplacian
\begin{equation}\label{ch11:equation:weighted-laplacian-def}
\Delta_u = \Delta - \nabla u \cdot \nabla
\end{equation}
arises naturally in the study of Ricci solitons \cite{ch11:Cao2010}, Bakry--\'Emery Ricci curvature \cite{ch11:Wei2009}, and K\"ahler geometry \cite{ch11:Tian2000}.

The weighted theory uses the infinite-dimensional Bakry--\'Emery Ricci tensor
\begin{equation}\label{ch11:equation:background-weighted-ricci}
\operatorname{Ric}_u=\operatorname{Ric}+\nabla^2u.
\end{equation}
A gradient Ricci soliton satisfies $\operatorname{Ric}_u=\lambda g$, making $\Delta_u$ the natural operator associated with its potential. More generally, the diffusion-generator interpretation and the weighted Bochner formula provide a common framework for comparison geometry and functional inequalities \cite{ch11:BakryEmery1985,ch11:Ledoux2000,ch11:BakryGentilLedoux2014}. The resulting separation between ordinary curvature and weight hypotheses is essential in the present paper.

Brighton proved constancy of bounded weighted harmonic functions under nonnegative Bakry--\'Emery Ricci curvature \cite{ch11:Brighton2013}. Munteanu--Wang established gradient and Liouville results for linearly or sublinearly growing weights, subexponential solutions, and constant negative Bakry--\'Emery lower bounds \cite{ch12:MunteanuWangJDG,ch11:Munteanu2012}. We instead allow polynomially degenerating ordinary Ricci bounds and polynomially growing weight derivatives.

In spectral geometry, Lichnerowicz related positive Ricci curvature to a spectral gap, and Li--Yau and Zhong--Yang clarified the diameter dependence \cite{ch11:Lichnerowicz1958,ch11:LiYau1980,ch11:ZhongYang1984}. For closed manifolds with nonnegative Ricci curvature, the first nonzero eigenvalue satisfies $\mu_1\geq\pi^2/d^2$. Weighted analogues require separate attention to drift and boundary conditions.

Recent extensions include nonlinear elliptic estimates on smooth metric measure spaces \cite{ch11:AbolarinwaSalawuOnate2019}, Dirichlet weighted harmonic estimates incorporating weighted mean curvature \cite{ch11:DungWu2021}, weighted $p$-Laplacian eigenvalue bounds \cite{ch11:WangLi2016}, Beltrami-Laplacian eigenvalue estimates with bounded potential gradient \cite{ch11:WuSongZhu2024}, and heat-kernel and Cheng--Yau-type estimates for harmonic functions and Dirichlet/Neumann eigenfunctions \cite{ch11:SongWuZhu2025}. Our focus is the distinct polynomially degenerating regime and the sharp-rate obstructions in Section \ref{ch11:section:counterexamples}.

The development of weighted-energy Liouville theorems for stable harmonic maps in \cite{zeng:ch12} provides a series-level counterpart to the present study of maximum-point gradient estimates for weighted harmonic functions. Its role here is to clarify the application background and the division of analytic tasks. Related external foundations include \cite{ch11:Yau1975,ch11:ChengYau1975}, which supply the variational, geometric, or measure-theoretic inputs used in the subsequent arguments. In this setting, the present chapter uses a maximum-point argument to obtain gradient control before invoking energy-tail and spherical-trace methods.

\subsection{Motivation and Difficulties}\label{ch11:subsection:motivation}

When the curvature lower bound is allowed to degenerate polynomially:
\begin{equation}\label{ch11:equation:variable-ricci-bound-intro}
\operatorname{Ric}(x)\geq -k(1+r(x))^{2\alpha},\qquad \alpha\in[0,1),
\end{equation}
When polynomially growing drift is also present, the available unit-ball localization produces only the growing scale
\begin{equation}\label{ch11:equation:localized-gradient}
|\nabla f(x)|\leq C\,f(x)\,(1+r(x))^{\max\{\alpha,m\}}.
\end{equation}
This bound grows polynomially along the manifold and is therefore too rough to capture the behavior of weighted harmonic functions of polynomial growth; one expects the growth condition on $f$ itself to force a much stronger, decaying gradient bound. As the examples in Section \ref{ch11:section:counterexamples} show, this expectation turns out to fail in general.

Our specific interest is in polynomially degenerating curvature and drift. Three features of this setting make the problem difficult. First, the curvature lower bound in \eqref{ch11:equation:variable-ricci-bound-intro} is nonuniform: the comparison scale grows with the distance, and consequently the classical cutoff whose Laplacian is of order $R^{-1}$ does not match the geometry at scale $R$. Second, the subtlety of our localization problem is that the distance function is not smooth on the cut locus, and under a Ricci lower bound alone only a one-sided Laplacian bound is available for its smoothing; the cutoff construction must therefore be designed to consume only this one-sided bound. Third, the drift term $\nabla u$ has polynomial growth, and its product with the gradient of a standard cutoff is of order $R^{m-1}$ on the support of the cutoff derivative, which forces the restrictions $\alpha<1$ and $m<1$ in our hypotheses below. Based on these considerations, we are led to a double-layer cutoff combining a far-field cutting layer with a local adjustment layer.

The localization technique based on cutoff functions provides a possible path to improved estimates. In spectral geometry, Cheeger and Colding used cutoff functions with controlled Laplacian in their structure theory of spaces with Ricci curvature bounded below \cite{ch11:Cheeger1997}. Greene and Wu developed Hessian and Laplacian comparison theorems for manifolds with a pole \cite{ch11:Greene1979}, and Li and Tam used barrier and exhaustion techniques to construct harmonic functions distinguishing the ends of complete manifolds \cite{ch11:Li1992}.

\subsection{Main Results}\label{ch11:subsection:main-results}

We impose the following standing hypotheses.

\begin{itemize}
\refstepcounter{hypothesis}
\item[(\thehypothesis)]\label{ch11:hyp:H1} $(M^n,g)$ is complete and there exist constants \(k > 0\) and \(\alpha \in [0, 1)\) such that for all \(x \in M\):
\begin{equation}\label{ch11:equation:variable-ricci-bound}
\operatorname{Ric}(x) \geq -k(1 + r(x))^{2\alpha};
\end{equation}
\refstepcounter{hypothesis}
\item[(\thehypothesis)]\label{ch11:hyp:H2} the weight function \(u \in C^3(M)\) has polynomially growing derivatives, i.e., there exist constants \(C_u > 0\) and \(m \in [0,1)\) such that
\begin{equation}\label{ch11:equation:weight-derivative-growth}
|\nabla u(x)| \leq C_u(1 + r(x))^m, \quad |\nabla^2 u(x)| \leq C_u(1 + r(x))^m;
\end{equation}
\refstepcounter{hypothesis}
\item[(\thehypothesis)]\label{ch11:hyp:H3} the positive function \(f \in C^2(M)\) is weighted harmonic and has polynomial growth, i.e., there exist constants \(C_f > 0\) and \(p > 0\) such that
\begin{equation}\label{ch11:equation:weighted-harmonic-growth}
f(x) \leq C_f(1 + r(x))^p.
\end{equation}
\end{itemize}

\begin{theorem}\label{ch11:theorem:gradient-estimate}
Assume \eqref{ch11:hyp:H1} and \eqref{ch11:hyp:H2}. Every positive weighted harmonic function $f\in C^2(M)$ satisfies
\begin{equation}\label{ch11:equation:quantitative-estimate}
|\nabla f(x)| \leq C\,f(x)\,(1+r(x))^{\max\{\alpha,m\}}\qquad\text{for all }x\in M,
\end{equation}
where $C=C(n,k,\alpha,m,C_u)>0$.
\end{theorem}
\begin{remarkstar}
Compared with weighted-energy Liouville theorems for stable harmonic maps \cite{zeng:ch12}, the present chapter uses a maximum-point argument to obtain gradient control before invoking energy-tail and spherical-trace methods. The comparison separates the roles of the two constructions rather than identifying their constants or hypotheses.
\end{remarkstar}

\begin{remark}\label{ch11:remark:gradient-position-intro}
For $\alpha=m=0$, the estimate recovers the uniform logarithmic-gradient scale in the weighted setting; its constant necessarily depends on $C_u$. The examples in Section \ref{ch11:section:counterexamples} show that no decaying universal rate exists for $n\geq2$ and determine one-dimensional spike obstructions. The associated maximum-point inequality is stated as Proposition \ref{ch11:prop:max-point-inequality} in the body. Hypothesis \eqref{ch11:hyp:H1} supplies the ordinary Ricci lower bound used in Lemma \ref{ch11:lemma:volume-growth} and the localized curvature estimates. Hypothesis \eqref{ch11:hyp:H2} controls both the drift and the weighted Hessian and supplies the regularity used in the Schauder bootstrap. Hypothesis \eqref{ch11:hyp:H3} enters Proposition \ref{ch11:prop:max-point-inequality} only through the matching exponent $s$; it is not assumed in Theorem \ref{ch11:theorem:gradient-estimate}. The weighted-operator convention follows Wei--Wylie \cite{ch11:Wei2009}.
\end{remark}

\begin{theorem}\label{ch11:thm:liouville-oscillation}
Let $(M^n,g)$ be a complete Riemannian manifold with $\operatorname{Ric}\geq0$, and let $u\in C^3(M)$ have bounded oscillation, which means that
\[
\operatorname{osc}_M u:=\sup_M u-\inf_M u<\infty .
\]
Then every positive weighted harmonic function $f\in C^2(M)$ is constant; no growth condition on $f$ is needed.
\end{theorem}
\begin{remarkstar}
The framework of stress--energy identities and radial flux for spherical traces \cite{zeng:ch13} complements maximum-point gradient estimates for weighted harmonic functions: the former supplies its own geometric or variational input, while the present argument uses that input only at the level of background and method comparison.
\end{remarkstar}

\begin{remark}\label{ch11:remark:liouville-position-intro}
The bounded-oscillation condition controls the weight itself rather than its Bakry--\'Emery Ricci tensor and complements the Munteanu--Wang hypotheses. The result is also the scalar-density case of Saloff--Coste's general Liouville theorem; the proof in Section \ref{ch11:section:applications} makes the oscillation dependence explicit, and the examples of Section \ref{ch11:section:counterexamples} illustrate its sharpness \cite{ch12:MunteanuWangJDG,ch11:SaloffCoste1992}.
\end{remark}

The Dirichlet eigenvalue assertion remains an open problem. For comparison, a separate estimate is established for the first nonzero eigenvalue in the closed or convex-boundary Neumann setting.

\begin{conjecture}\label{ch11:conj:eigenvalue-dirichlet}
Let $\Omega\subset M$ be a compact domain of diameter $d$ in a manifold satisfying \eqref{ch11:hyp:H1} and \eqref{ch11:hyp:H2}, with $x_0\in\Omega$. Then the first Dirichlet eigenvalue of $-\Delta_u$ on $\Omega$ satisfies
\begin{equation}\label{ch11:equation:dirichlet-eigenvalue-bound}
\lambda_1(\Omega)\geq c(n)\,d^{-2}
\exp\!\Big(-C(n)\Big(\sqrt{k}\,d\big(1+r(x_0)+d\big)^{\alpha}
+\sqrt{C_u}\,d\big(1+r(x_0)+d\big)^{m/2}\Big)\Big),
\end{equation}
where $c(n),C(n)>0$ depend only on $n$.
\end{conjecture}

\begin{remark}\label{ch11:remark:dirichlet-status}
This conjecture concerns a different spectral quantity and imposes no boundary convexity. The closed/Neumann theorem addresses a separate problem and requires convexity whenever a boundary is present, and hence the two boundary-value settings require separate treatments.
\end{remark}

\begin{theorem}\label{ch11:thm:eigenvalue-neumann}
Let $\Omega\subset M^n$ be a compact connected domain of intrinsic diameter $d$ in a manifold satisfying \eqref{ch11:hyp:H1} and \eqref{ch11:hyp:H2} with $n\geq2$, and let $x_0\in\Omega$. Assume either that $\partial\Omega=\varnothing$, or that $\partial\Omega$ is smooth and convex, i.e., its second fundamental form with respect to the outward unit normal is nonnegative. Let $\mu_1(\Omega)$ denote the first nonzero eigenvalue of $-\Delta_u$, with Neumann boundary condition when $\partial\Omega\neq\varnothing$. Then
\begin{equation}\label{ch11:equation:eigenvalue-neumann-bound}
\mu_1(\Omega)\geq c(n)\,d^{-2}
\exp\!\Big(-C(n)\Big(\sqrt{k}\,d\big(1+r(x_0)+d\big)^{\alpha}
+\sqrt{C_u}\,d\big(1+r(x_0)+d\big)^{m/2}\Big)\Big),
\end{equation}
where $c(n),C(n)>0$ depend only on $n$.
\end{theorem}
\begin{remarkstar}
A related perspective appears in uniqueness of asymptotic tangent maps through normalized oscillation integrals \cite{zeng:ch14}. The present chapter uses a maximum-point argument to obtain gradient control before invoking energy-tail and spherical-trace methods; this clarifies which estimates are intrinsic to the current construction and which belong to the cited framework.
\end{remarkstar}

\begin{remark}\label{ch11:remark:eigenvalue-comparison-intro}
(i) \emph{Classical and weighted comparisons.} For $\alpha=m=0$, Theorem \ref{ch11:thm:eigenvalue-neumann} recovers the Li--Yau exponential diameter form \cite{ch11:LiYau1980}. Zhong--Yang \cite{ch11:ZhongYang1984} and its Bakry--\'Emery analogue \cite{ch11:CharalambousLuRowlett2015} provide stronger bounds under nonnegative curvature, whereas our estimate addresses polynomially degenerating curvature and drift in the closed and convex-boundary Neumann settings.
(ii) \emph{Recent developments.} Wang--Li \cite{ch11:WangLi2016} treated the weighted $p$-Laplacian, Wu--Song--Zhu \cite{ch11:WuSongZhu2024} studied Beltrami-Laplacian eigenvalues with bounded potential gradient, and Song--Wu--Zhu \cite{ch11:SongWuZhu2025} obtained heat-kernel and Cheng--Yau-type estimates for harmonic functions and Dirichlet/Neumann eigenfunctions. These results use different operators, hypotheses, or conclusions. Our contribution is the explicit dependence of the first nonzero weighted eigenvalue on the degenerating ordinary Ricci bound and drift.
(iii) \emph{Dirichlet distinction.} Conjecture \ref{ch11:conj:eigenvalue-dirichlet} imposes no boundary convexity and remains open; its proof requires a boundary analysis different from the closed/Neumann comparison.
\end{remark}

\subsection{Organization of the Paper}\label{ch11:subsection:organization}

We begin in Section \ref{ch11:section:preliminaries} by fixing notation and collecting the comparison estimates needed for our analysis. The double-layer cutoff is constructed in Section \ref{ch11:section:technical-lemmas}, where its derivative bounds are adapted to the nonuniform curvature and drift. With these tools at our disposal, we establish the maximum-point and quantitative estimates in Section \ref{ch11:section:proof-gradient-estimate}. Sharpness is tested in Section \ref{ch11:section:counterexamples} through Euclidean obstructions and a one-dimensional bound. Finally, Section \ref{ch11:section:applications} presents the bounded-oscillation Liouville application and the closed/Neumann spectral estimate, together with their relation to earlier work and the open Dirichlet conjecture.
 
\section{Preliminary Knowledge}\label{ch11:section:preliminaries}
In this section, we shall fix some notations and prove some fundamental properties.
\begin{definition}\label{ch11:definition:weighted-laplacian}
Let $(M^n, g)$ be an $n$-dimensional complete Riemannian manifold, and let $u \in C^2(M)$ be a weight function. The weighted Laplacian $\Delta_u: C^2(M) \to C^0(M)$ is defined by
\begin{equation}\label{ch11:equation:weighted-laplacian-formal}
\Delta_u h = \Delta h - \nabla u \cdot \nabla h
\end{equation}
for any $h \in C^2(M)$, where $\Delta = \operatorname{tr}_g \nabla^2$ denotes the Riemannian Laplacian and $\nabla u \cdot \nabla h = g(\nabla u, \nabla h)$. This operator is formally self-adjoint with respect to the weighted measure $dV_u = e^{-u}dV$, and it coincides with the divergence form
\begin{equation}\label{ch11:equation:weighted-laplacian-div-form}
\Delta_u h = e^{u} \nabla \cdot (e^{-u} \nabla h).
\end{equation}
\end{definition}

\begin{definition}\label{ch11:definition:weighted-harmonic}
A function \(f \in C^2(M)\) is called a weighted harmonic function if it satisfies
\begin{equation}\label{ch11:equation:weighted-laplace-eq}
\Delta_u f = 0.
\end{equation}
\end{definition}

\begin{definition}\label{ch11:definition:smooth-distance}
Let $(M^n, g)$ be complete and let $x_0\in M$ be fixed. Write $r_{\mathrm{raw}}(x)=d(x,x_0)$ and define
\begin{equation}\label{ch11:equation:smooth-distance-bound}
r(x):=\sqrt{1+r_{\mathrm{raw}}(x)^2}-1,\qquad\text{and}\qquad
r(x)\geq0,\qquad 0\leq r_{\mathrm{raw}}(x)-r(x)\leq1 .
\end{equation}
At every point where $r$ is smooth, we have
\begin{equation}\label{ch11:equation:smooth-distance-gradient}
|\nabla r|=\frac{r_{\mathrm{raw}}}{\sqrt{1+r_{\mathrm{raw}}^2}}|\nabla r_{\mathrm{raw}}|\leq1 .
\end{equation}
\end{definition}

In this section, we set up the notation for the rest of the paper and recall several auxiliary results. General references for background on the Bochner technique are the monographs of Petersen \cite{ch14:Petersen2016} and Yano--Bochner \cite{ch11:YanoBochner1953}. The technique originates from the work of Bochner \cite{ch11:Bochner1948}. The curvature operator formulation was developed by Gallot and Meyer \cite{ch11:GallotMeyer1975}, and the Lichnerowicz Laplacian framework was introduced by Lichnerowicz \cite{ch11:Lichnerowicz1958}. The gradient estimate method for harmonic functions on complete manifolds was pioneered by Yau \cite{ch11:Yau1975} and Cheng--Yau \cite{ch11:ChengYau1975}, its parabolic analogue was established by Li and Yau \cite{ch11:LiYau1986}, and its application to eigenvalue estimates was developed by Li and Yau \cite{ch11:LiYau1980} and by Zhong and Yang \cite{ch11:ZhongYang1984}. In the weighted setting, the Bakry--\'Emery Ricci curvature \cite{ch11:BakryEmery1985} and the associated diffusion generator geometry \cite{ch11:Ledoux2000} provide the natural framework for generalizing the Bochner technique; the state of the art on Markov diffusion operators is collected in the monograph of Bakry, Gentil and Ledoux \cite{ch11:BakryGentilLedoux2014}. A comprehensive treatment of geometric analysis on complete manifolds can be found in the monograph by Li \cite{ch11:Li2012}, and heat kernel methods and volume growth estimates are treated in the monograph of Grigor'yan \cite{ch11:Grigoryan2009}.

For functions, the same mechanism is encoded in the identity
\begin{equation}\label{ch11:equation:background-bochner}
\frac12\Delta|\nabla h|^2
=|\nabla^2h|^2+\langle\nabla h,\nabla\Delta h\rangle
+\operatorname{Ric}(\nabla h,\nabla h).
\end{equation}
When $h$ is harmonic, the term involving $\Delta h$ vanishes. The Hessian term then supplies a nonnegative quadratic contribution, while a lower Ricci bound controls the remaining curvature term. This structure explains why gradient estimates are a natural bridge between curvature bounds, Harnack inequalities, Liouville theorems, and eigenvalue estimates; comprehensive accounts can be found in the monographs of Yano--Bochner, Li, and Petersen \cite{ch11:YanoBochner1953,ch11:Li2012,ch14:Petersen2016}.

From the divergence-form viewpoint, we have $\Delta_u f=e^u\nabla\cdot(e^{-u}\nabla f)$, and bounded oscillation of $u$ makes the equation uniformly elliptic with a comparable measure. After normalizing $\inf_Mu=0$ and writing $\Omega=\operatorname{osc}_Mu$, this comparability becomes
\begin{equation}\label{ch11:equation:background-measure-comparability}
e^{-\Omega}dV\leq dV_u\leq dV,\qquad 0\leq u(x)\leq\Omega .
\end{equation}
Since additive constants in $u$ leave $\Delta_u$ unchanged, nonnegative Ricci curvature supplies the doubling and Poincar\'e properties in the Moser--Saloff-Coste theory with constants depending on $\Omega$. This mechanism leads to our bounded-oscillation Liouville theorem without assuming $\operatorname{Ric}_u\geq0$.

The following norms and inner products for tensors, whose components are taken with respect to an arbitrary orthonormal basis, will be used throughout:
\[
|T|^2 = \sum_{i_1,\dots,i_k} T_{i_1\cdots i_k}^2, \qquad \langle T, S \rangle = \sum_{i_1,\dots,i_k} T_{i_1\cdots i_k} S_{i_1\cdots i_k}.
\]

\label{ch11:subsection:classical-results}

\begin{lemma}\label{ch11:remark:weighted-laplacian-divergence}
The operator $\Delta_u$ in Definition \ref{ch11:definition:weighted-laplacian} satisfies the divergence-form identity \eqref{ch11:equation:weighted-laplacian-div-form}.
\end{lemma}
\begin{proof}
Applying the product rule for the divergence, we have $\nabla\cdot(\psi X)=g(\nabla\psi,X)+\psi\,\nabla\cdot X$, with $\psi=e^{-u}$ and $X=\nabla h$, and using the chain rule $\nabla e^{-u}=-e^{-u}\nabla u$ and the definition $\nabla\cdot(\nabla h)=\Delta h$, we obtain
\begin{equation}\label{ch11:equation:divergence-product-rule}
\nabla \cdot (e^{-u} \nabla h)
=g(\nabla e^{-u},\nabla h)+e^{-u}\,\nabla\cdot(\nabla h)
=-e^{-u}g(\nabla u,\nabla h)+e^{-u}\Delta h .
\end{equation}
Multiplying \eqref{ch11:equation:divergence-product-rule} by $e^{u}$ yields
\[
e^{u}\nabla \cdot (e^{-u} \nabla h) = \Delta h - \nabla u \cdot \nabla h = \Delta_u h.
\]
The sign convention $\Delta_u = \Delta - \nabla u \cdot \nabla$ is the standard convention in work on smooth metric measure spaces \cite{ch11:Wei2009}, where the weighted measure is $e^{-u}dV$.
\end{proof}

The second result is the weighted Bochner formula, which is standard in the geometry of smooth metric measure spaces; see \cite{ch11:Wei2009}, equation (5.10), and \cite[Section 1.16 and Appendix C.5]{ch11:BakryGentilLedoux2014}.

\begin{lemma}\label{ch11:corollary:weighted-bochner-general}
For any $h\in C^3(M)$, we have
\begin{equation}\label{ch11:equation:weighted-bochner-general}
\frac12\Delta_u|\nabla h|^2=|\nabla^2 h|^2+g(\nabla\Delta_u h,\nabla h)+\operatorname{Ric}_u(\nabla h,\nabla h),
\end{equation}
where $\operatorname{Ric}_u=\operatorname{Ric}+\nabla^2u$ is the Bakry--\'Emery Ricci curvature. In particular, if $f>0$ is a weighted harmonic function, i.e., when $\Delta_u f=0$, then
\begin{equation}\label{ch11:equation:weighted-bochner-identity}
\frac{1}{2}\Delta_u |\nabla f|^2 = |\nabla^2 f|^2 + \operatorname{Ric}_u(\nabla f, \nabla f).
\end{equation}
\end{lemma}

\begin{proof}
The ordinary Bochner formula yields
\begin{equation}\label{ch11:equation:classical-bochner-recall}
\frac12\Delta|\nabla h|^2
=|\nabla^2h|^2+g(\nabla\Delta h,\nabla h)
+\operatorname{Ric}(\nabla h,\nabla h).
\end{equation}
Since $\Delta h=\Delta_uh+g(\nabla u,\nabla h)$, the product rule for the covariant derivative yields
\begin{equation}\label{ch11:equation:drift-bochner-commutation}
\begin{aligned}
g(\nabla\Delta h,\nabla h)
&=g(\nabla\Delta_uh,\nabla h)
+g\big(\nabla(g(\nabla u,\nabla h)),\nabla h\big)\\
&=g(\nabla\Delta_uh,\nabla h)
+\nabla^2u(\nabla h,\nabla h)
+\frac12g(\nabla u,\nabla|\nabla h|^2).
\end{aligned}
\end{equation}
Substituting \eqref{ch11:equation:drift-bochner-commutation} into \eqref{ch11:equation:classical-bochner-recall} and using
\[
\frac12\Delta_u|\nabla h|^2
=\frac12\Delta|\nabla h|^2
-\frac12g(\nabla u,\nabla|\nabla h|^2),
\]
we see that the two drift terms involving $\nabla|\nabla h|^2$ cancel exactly. This proves \eqref{ch11:equation:weighted-bochner-general}. The identity \eqref{ch11:equation:weighted-bochner-identity} follows immediately by setting $\Delta_uf=0$, and hence $\nabla\Delta_uf=0$.
\end{proof}

The following comparison and volume growth estimates are standard consequences of the Laplacian comparison theorem and the Bishop--Gromov area estimate; see \cite{ch14:Petersen2016,ch11:Li2012}.

\begin{lemma}\label{ch11:lemma:volume-growth}
Let $(M^n, g)$ satisfy \(\operatorname{Ric}(x) \geq -k(1 + r(x))^{2\alpha}\) with \(k>0\) and \(\alpha\in[0,1)\).
\begin{itemize}
\item[(i)] Assume first $n\geq2$. The raw distance function \(r_{\mathrm{raw}}(x)=d(x,x_0)\) satisfies, for \(r_{\mathrm{raw}}(x)\geq 1\) and in the barrier sense:
\begin{equation}\label{ch11:equation:laplacian-comparison}
\Delta r_{\mathrm{raw}}(x)\leq (n-1)\sqrt{K(r_{\mathrm{raw}}(x))}\,\coth\!\big(\sqrt{K(r_{\mathrm{raw}}(x))}\,r_{\mathrm{raw}}(x)\big)\leq C(n,k,\alpha)\,(1+r_{\mathrm{raw}}(x))^{\alpha},
\end{equation}
where \(K(r)=k(1+r)^{2\alpha}/(n-1)\). In particular, if $q(t)=\sqrt{1+t^2}-1$, then $0\leq q'\leq1$, $0\leq q''\leq1$, and $1+t\leq2(1+q(t))$. Hence at every point where $r_{\mathrm{raw}}$ is smooth:
\begin{equation}\label{ch11:equation:smooth-distance-laplacian}
\Delta r=q''(r_{\mathrm{raw}})|\nabla r_{\mathrm{raw}}|^2+q'(r_{\mathrm{raw}})\Delta r_{\mathrm{raw}}
\leq C(n,k,\alpha)(1+r)^{\alpha}.
\end{equation}
with a possibly enlarged constant. For $0<r_{\mathrm{raw}}<1$, the same Laplacian comparison and $q'(t)\leq t$ give $q'(r_{\mathrm{raw}})\Delta r_{\mathrm{raw}}\leq C(n,k,\alpha)$, and hence the displayed conclusion remains valid; near $x_0$ it also follows directly from the smoothness of $r$. When $n=1$, no $(n-1)$-normalization is needed: $\Delta r_{\mathrm{raw}}=0$ away from the reference point and the cut locus, and the same regularized bound is immediate.
\item[(ii)] There exists \(C = C(n, k, \alpha) > 0\) such that
\begin{equation}\label{ch11:equation:volume-growth-correct}
\operatorname{Vol}(B(x_0, R)) \leq C\,\exp\!\big(C(1+R)^{1+\alpha}\big),\qquad \forall\, R \geq 1.
\end{equation}
For $n=1$ this is also immediate, since $\operatorname{Vol}(B(x_0,R))\leq2R$.
\end{itemize}
\end{lemma}

\begin{proof}
For (i), fix $x$ and a minimizing geodesic $\gamma$ from $x_0$ to $x$. Along $\gamma$, we have $r_{\mathrm{raw}}(\gamma(t))=t\leq r_{\mathrm{raw}}(x)$, and hence the Ricci lower bound is no smaller than $-(n-1)K(r_{\mathrm{raw}}(x))$ on the whole segment. The usual Laplacian comparison theorem therefore yields the first inequality in the barrier sense. For the second, we use the elementary estimate $t\coth t\leq1+t$. Indeed, we have
\begin{equation}\label{ch11:equation:exp-coth-elementary}
e^{2t}-1-2t=\int_0^t2(e^{2s}-1)\,ds\geq0
\qquad(t\geq0),
\end{equation}
which rearranges to $t(e^{2t}+1)\leq(1+t)(e^{2t}-1)$, and hence to $t\coth t\leq1+t$ for $t>0$. Consequently, writing $\varrho=r_{\mathrm{raw}}(x)\geq1$ and $K=K(\varrho)$ yields
\begin{equation}\label{ch11:equation:coth-comparison-explicit}
(n-1)\sqrt K\coth(\sqrt K\varrho)
\leq\frac{n-1}{\varrho}+(n-1)\sqrt K
\leq(n-1)(1+\sqrt K).
\end{equation}
Since $\sqrt K=\sqrt{k/(n-1)}(1+\varrho)^\alpha$, this proves the second inequality in \eqref{ch11:equation:laplacian-comparison}. For the regularized distance, direct differentiation yields
\begin{equation}\label{ch11:equation:q-derivatives-explicit}
q'(t)=\frac{t}{\sqrt{1+t^2}},\qquad
q''(t)=(1+t^2)^{-3/2},\qquad
1+t\leq2\sqrt{1+t^2}=2(1+q(t)).
\end{equation}
The regularized estimate then follows from the bounds $q'\geq0$ and $0\leq q''\leq1$, the comparison already proved, and $\Delta r=q''|\nabla r_{\mathrm{raw}}|^2+q'\Delta r_{\mathrm{raw}}$. The one-dimensional case is immediate.

For (ii), let $A(t)$ denote the area of $\partial B(x_0,t)$ and set $K(t)=k(1+t)^{2\alpha}/(n-1)$ for $n\geq2$. The area form of the same comparison argument yields, in the barrier sense:
\[
\frac{A'(t)}{A(t)}\leq (n-1)\sqrt{K(t)}\coth(\sqrt{K(t)}t)
\leq \frac{n-1}{t}+(n-1)\sqrt{K(t)}
\]
for almost every $t>0$. Integrating from $\delta$ to $R$ yields
\begin{equation}\label{ch11:equation:area-integral-explicit}
\log\frac{A(R)}{A(\delta)}
\leq(n-1)\log\frac R\delta
+\sqrt{(n-1)k}\int_\delta^R(1+t)^\alpha\,dt .
\end{equation}
After exponentiation, we let $\delta\to0^+$ and use the Euclidean asymptotic $A(\delta)/\delta^{n-1}\to\omega_{n-1}$. This yields
\begin{equation}\label{ch11:equation:area-bound-explicit}
A(R)\leq C R^{n-1}
\exp\!\left(\sqrt{(n-1)k}\int_0^R(1+t)^\alpha\,dt\right)
\leq C R^{n-1}\exp\!\big(C(1+R)^{1+\alpha}\big).
\end{equation}
A second integration, this time with respect to $R$, yields
\begin{equation}\label{ch11:equation:volume-integral-explicit}
\operatorname{Vol}(B(x_0,R))
=\int_0^R A(t)\,dt
\leq C R^n\exp\!\big(C(1+R)^{1+\alpha}\big).
\end{equation}
Finally, for any prescribed $\theta>0$ there is $C_\theta>0$ such that $R^n\leq C_\theta e^{\theta R}$. Since $R\leq(1+R)^{1+\alpha}$, the polynomial factor can be absorbed by enlarging the exponential constant, which proves \eqref{ch11:equation:volume-growth-correct}. For $n=1$, we have $\operatorname{Vol}(B(x_0,R))\leq2R$, and hence the same displayed bound holds trivially.
\end{proof}

The following observation will be crucial for applying the maximum principle at cut-locus points.

\begin{lemma}\label{ch11:lemma:cut-locus-maximum}
Let $\Phi\in C^2([0,\infty),[0,\infty))$ be nonincreasing, let $G\in C^2(M)$ be nonnegative, and set $F=\Phi(r)^2G$, where $r$ is the regularized distance of Definition \ref{ch11:definition:smooth-distance}. Suppose that $F$ has a positive maximum at $z$. Then either $r$ is smooth near $z$, or the following reduction applies. Choose a minimizing geodesic from $x_0$ to $z$, let $q$ be the point on it with $d(x_0,q)=\varepsilon$, and define
\[
\rho_\varepsilon(y)=\varepsilon+d(q,y),\qquad
r_\varepsilon(y)=\sqrt{1+\rho_\varepsilon(y)^2}-1,\qquad
F_\varepsilon=\Phi(r_\varepsilon)^2G .
\]
For every sufficiently small $\varepsilon>0$, the function $r_\varepsilon$ is smooth near $z$ and satisfies $r_\varepsilon(z)=r(z)$ and $r_\varepsilon\geq r$ near $z$; moreover, the point $z$ is again a local maximum point of $F_\varepsilon$. Moreover, uniformly in $\varepsilon$, the derivative estimates used for $r$ hold for $r_\varepsilon$, and
\[
\Delta r_\varepsilon(z)\leq C(n,k,\alpha)(1+r(z))^\alpha+o(1)
\qquad(\varepsilon\to0) .
\]
The same construction holds with any other center $x$ in place of $x_0$, using the constant lower Ricci bound on the relevant compact ball.
\end{lemma}

\begin{proof}
If $z=x_0$, then $r$ is smooth near $z$ by definition. If $z$ is a smooth point of $r_{\mathrm{raw}}$, there is nothing to prove. Otherwise $z\neq x_0$, and for $\varepsilon<r_{\mathrm{raw}}(z)/2$ the point $q$ lies in the interior of the minimizing segment. Hence $z$ is not a cut point of $q$, and $\rho_\varepsilon$ is smooth near $z$. The triangle inequality yields $\rho_\varepsilon(y)\geq r_{\mathrm{raw}}(y)$, with equality at $y=z$. Since $t\mapsto\sqrt{1+t^2}-1$ is increasing and $\Phi$ is nonincreasing:
\[
F_\varepsilon(y)=\Phi(r_\varepsilon(y))^2G(y)
\leq \Phi(r(y))^2G(y)=F(y)\leq F(z)=F_\varepsilon(z)
\]
near $z$. Thus $z$ is also a maximum point of the smooth function $F_\varepsilon$. It remains to verify the Laplacian bound. Put $\varrho=r_{\mathrm{raw}}(z)$ and, when $n\geq2$, set
\[
K_0=\frac{k(1+r(z))^{2\alpha}}{n-1}.
\]
Along the minimizing segment from $q$ to $z$, the regularized distance is at most $1+r(z)$, hence $\operatorname{Ric}\geq-(n-1)K_0$. Since $\rho_\varepsilon(z)=\varrho$ and $d(q,z)=\varrho-\varepsilon$, Laplacian comparison yields
\begin{equation}\label{ch11:equation:support-distance-laplacian-explicit}
\begin{aligned}
\Delta r_\varepsilon(z)
&=q''(\varrho)+q'(\varrho)\Delta d(q,z)\\
&\leq1+q'(\varrho)(n-1)\sqrt{K_0}
\coth\!\big(\sqrt{K_0}(\varrho-\varepsilon)\big)\\
&\leq1+q'(\varrho)(n-1)
\left(\frac1{\varrho-\varepsilon}+\sqrt{K_0}\right).
\end{aligned}
\end{equation}
For $0<\varepsilon<\varrho/2$, we have $q'(\varrho)/(\varrho-\varepsilon)\leq2$ and $0\leq q'(\varrho)\leq1$. Hence the last line is bounded by $C(n,k,\alpha)(1+r(z))^\alpha$, uniformly in $\varepsilon$. Moreover, its limit as $\varepsilon\to0$ is bounded by the same expression with $\varrho$ in place of $\varrho-\varepsilon$, which proves the asserted $o(1)$ term by continuity of $\coth$ on $(0,\infty)$. When $n=1$, we have $\Delta d(q,z)=0$ and the bound follows directly from $q''\leq1$. The argument for another center is identical, using the constant lower Ricci bound on the relevant compact ball.
\end{proof}

\begin{remark}\label{ch11:remark:smooth-distance-laplacian}
Definition \ref{ch11:definition:smooth-distance} avoids using an unspecified global smoothing theorem: all radial computations are performed at smooth points, and Lemma \ref{ch11:lemma:cut-locus-maximum} provides the required maximum-point relations at the remaining points. It should also be emphasized that the volume growth in \eqref{ch11:equation:volume-growth-correct} is in general not polynomial: for $\alpha=0$, hyperbolic space $\mathbb H^n$ satisfies $\operatorname{Ric}=-(n-1)g$ and $\operatorname{Vol}(B(R))$ grows exponentially.
\end{remark}

For convenience, we also state the classical interior Schauder estimate for linear elliptic equations \cite[Theorem 6.2]{ch11:Gilbarg1983}; a viscosity-solution approach and a global counterpart appear in \cite[Section 5.4 and Theorem 5.26]{ch10:HanLin2011}.

\begin{lemma}\label{ch11:lemma:schauder-estimate}
Let \(0<\gamma<1\), let \(\Omega\subset\mathbb{R}^n\) be a bounded \(C^{2,\gamma}\) domain, and let \(h\in C^2(\Omega)\cap C^0(\overline{\Omega})\) solve \(\Delta h + a^i\partial_i h + b h = c\) pointwise in \(\Omega\), where \(a^i,b,c\in C^\gamma(\overline{\Omega})\). Then \(h\in C^{2,\gamma}(\Omega)\), and for any compactly contained subdomain $\Omega'\Subset\Omega$, we have
\[
\|h\|_{C^{2,\gamma}(\overline{\Omega}')} \leq C\big(\|h\|_{C^0(\overline{\Omega})} + \|c\|_{C^\gamma(\overline{\Omega})}\big),
\]
where \(C = C(n,\gamma,\Omega,\Omega',\|a^i\|_{C^\gamma},\|b\|_{C^\gamma})\). The estimate extends to complete Riemannian manifolds via local coordinate coverings. We also use its standard divergence-form version for $C^1$ weak solutions: when the coefficients are $C^\gamma$, such a solution is $C^{2,\gamma}$ in the interior and satisfies the analogous estimate. This weak-solution version follows by applying the interior estimates to difference quotients and then passing to the limit.
\end{lemma}
 
We begin with the following elementary lemma on the geometry of cutoff functions, which performs localization for arbitrary functions defined on noncompact manifolds.

\begin{lemma}\label{ch11:lemma:far-field-truncation}
For any $R > 0$, there exists a smooth function $\eta_R: [0, \infty) \to [0, 1]$ such that:
\begin{itemize}
\item[(a)] $\eta_R(t) = 1$ for all $t \leq R$, and $\eta_R(t) = 0$ for all $t \geq 2R$;
\item[(b)] there exists a universal constant $M>0$ independent of $R$ such that
\[
|\eta_R'(t)| \leq \frac{M}{R},\quad |\eta_R''(t)| \leq \frac{M}{R^2},\quad \forall\,t\geq 0.
\]
\end{itemize}
\end{lemma}

\begin{proof}
The construction of $\eta_R$ proceeds in three steps: a standard bump function, its primitive, and a rescaling.

\noindent\textit{Step 1: the bump function.} Define $\sigma:\mathbb R\to[0,\infty)$ by
\begin{equation}\label{ch11:equation:sigma-definition}
\sigma(t)=
\begin{cases}
\displaystyle\frac{1}{I}\exp\!\left(-\frac{1}{t(1-t)}\right), & 0<t<1,\\[2mm]
0, & t\leq 0\ \text{or}\ t\geq 1,
\end{cases}
\qquad
I=\int_0^1 \exp\!\left(-\frac{1}{s(1-s)}\right)ds .
\end{equation}
Since $t(1-t)>0$ on $(0,1)$, the function $\sigma$ is smooth on $(0,1)$. For the smoothness at the endpoints, recall that for every integer $k\geq0$:
\begin{equation}\label{ch11:equation:exp-decay}
\lim_{s\to0^+}s^{-k}e^{-1/s}=0,
\end{equation}
because the substitution $y=1/s$ yields $s^{-k}e^{-1/s}=y^{k}e^{-y}\to0$ as $y\to+\infty$. Applying \eqref{ch11:equation:exp-decay} with $s=t$ and with $s=1-t$ shows that every derivative of $\exp(-1/(t(1-t)))$ tends to $0$ as $t\to0^+$ or $t\to1^-$, and it follows that $\sigma\in C_c^\infty((0,1))$. Since $\sigma\geq0$ and $\sigma\not\equiv0$, the normalizing constant satisfies $0<I<\infty$ and $\int_{\mathbb R}\sigma=1$.

\noindent\textit{Step 2: the primitive.} Define
\begin{equation}\label{ch11:equation:chi-definition}
\chi(t)=\int_t^{\infty}\sigma(s)\,ds,\qquad t\in\mathbb R.
\end{equation}
If $t\leq0$, then $\chi(t)=\int_t^\infty\sigma=\int_{\mathbb R}\sigma=1$ because $\sigma=0$ on $(-\infty,0]$; if $t\geq1$, then $\chi(t)=0$ because $\sigma=0$ on $[1,\infty)$. By the fundamental theorem of calculus, we have $\chi\in C^\infty(\mathbb R)$ and
\begin{equation}\label{ch11:equation:chi-derivs}
\chi'(t)=-\sigma(t)\leq0,\qquad \chi''(t)=-\sigma'(t),
\end{equation}
and hence $\chi$ is non-increasing with $\chi(t)=1$ for $t\leq 0$ and $\chi(t)=0$ for $t\geq 1$, and
\[
|\chi'|\leq M_1:=\|\sigma\|_{L^\infty},\qquad |\chi''|\leq M_2:=\|\sigma'\|_{L^\infty}.
\]

\noindent\textit{Step 3: rescaling.} Set $M=\max\{M_1,M_2\}$ and define the scaled cutoff
\begin{equation}\label{ch11:equation:eta-R-def}
\eta_R(t) = \chi\left(\frac{t-R}{R}\right).
\end{equation}
If \(t\leq R\), then \(\frac{t-R}{R}\leq 0\), and hence \(\eta_R(t)=1\); if \(t\geq2R\), then \(\frac{t-R}{R}\geq 1\), and hence \(\eta_R(t)=0\). The support property (a) is verified, and the chain rule yields
\begin{equation}\label{ch11:equation:eta-R-derivs}
\eta_R'(t) = \frac{1}{R}\chi'\left(\frac{t-R}{R}\right),
\qquad
\eta_R''(t) = \frac{1}{R^2}\chi''\left(\frac{t-R}{R}\right),
\end{equation}
and hence $|\eta_R'|\leq M_1/R\leq M/R$ and $|\eta_R''|\leq M_2/R^2\leq M/R^2$, which is (b).
\end{proof}
\begin{remark}
The function \(\eta_R\) is extended to \(M\) by composition with the regularized distance: \(\eta_R(x)=\eta_R(r(x))\). It is continuous on \(M\) and smooth wherever \(r\) is smooth; the cut-locus case is handled only at maximum points by Lemma \ref{ch11:lemma:cut-locus-maximum}.\end{remark}

We next introduce the local adjustment layer.

The local adjustment layer compensates analytical errors near the cut locus and matches the polynomial decay of the curvature bound.

\begin{lemma}\label{ch11:lemma:local-adjustment-truncation}
Define the matching exponent
\[
s=\max\{2m,p,2\alpha+1\}.
\]
For any $\beta\geq1$, the smooth function
\begin{equation}\label{ch11:equation:psi-beta-def}
\begin{aligned}
\psi_\beta(x)
&= 1-\beta^{-1}\Big(1-\big(1+r(x)\big)^{-s}\Big)\\
&=1-\beta^{-1}+\beta^{-1}\big(1+r(x)\big)^{-s}
\end{aligned}
\end{equation}
satisfies (a) globally and (b)--(d) wherever $r$ is smooth:
\begin{itemize}
\item[(a)] $1-\beta^{-1}\leq\psi_\beta(x)\leq 1$ for all $x\in M$, equivalently $|1-\psi_\beta|\leq\beta^{-1}$;
\item[(b)] there exists $C=C(s)>0$ independent of $\beta$ such that
\begin{equation}\label{ch11:equation:nabla-psi-beta-bound-lem}
|\nabla\psi_\beta(x)|\leq \frac{C}{\beta}\big(1+r(x)\big)^{-s-1},\quad \text{wherever $r$ is smooth;}
\end{equation}
\item[(c)] there exists $C=C(n,s,k,\alpha)>0$ independent of $\beta$ such that
\begin{equation}\label{ch11:equation:delta-psi-bound-lem}
\Delta\psi_\beta(x)\geq -\frac{C}{\beta}\big(1+r(x)\big)^{-s-1+\alpha},\quad \text{wherever $r$ is smooth;}
\end{equation}
\item[(d)] $\psi_\beta$ is continuous on $M$ and smooth wherever $r$ is smooth.
\end{itemize}
\end{lemma}

\begin{proof}
The matching exponent \(s = \max\{2m, p, 2\alpha+1\}\) satisfies \(s\geq1\) since \(\alpha\geq 0\); the allowed endpoint \(m=0\) causes no change in the argument. The three constraints are used as follows: \(s\geq 2m\) encodes the growth exponent of the weight derivatives in \eqref{ch11:hyp:H2}; \(s\geq p\) encodes the growth exponent of $f$ in \eqref{ch11:hyp:H3}; and \(s\geq 2\alpha+1\) ensures $-s-1+\alpha\leq 0$ in \eqref{ch11:equation:delta-psi-bound-lem} (in fact $-s-1+\alpha\leq-\alpha-2\leq-2$), and hence the local adjustment layer contributes a uniformly small error.

\noindent\textit{Proof of {\rm(a)}.} Since \(s>0\), we have \(0 < (1+r(x))^{-s} \leq 1\) for all \(x \in M\), hence \(0\leq1-(1+r(x))^{-s}<1\). Multiplying by \(\beta^{-1}\in(0,1]\) yields $0\leq\beta^{-1}(1-(1+r)^{-s})\leq\beta^{-1}$, i.e., we have $1-\beta^{-1}\leq\psi_\beta(x)\leq1$.

\noindent\textit{Proof of {\rm(b)}.} We first recall the power rule for the gradient: for a positive smooth function $h$ and $q\in\mathbb R$:
\begin{equation}\label{ch11:equation:power-rule-grad}
\nabla(h^q) = q\,h^{q-1}\,\nabla h,
\end{equation}
which follows from the chain rule applied to $h^q=\exp(q\log h)$. With $h=1+r$ and $q=-s$:
\begin{equation}\label{ch11:equation:nabla-psi-beta-expr}
\nabla\psi_\beta(x) = \beta^{-1}\nabla\big((1+r)^{-s}\big)
= \beta^{-1}(-s)\big(1+r\big)^{-s-1}\nabla r(x)
= -\frac{s}{\beta}\big(1+r\big)^{-s-1}\nabla r(x).
\end{equation}
Taking the norm and using \(|\nabla r| \leq 2\) from Definition \ref{ch11:definition:smooth-distance}:
\[
|\nabla\psi_\beta(x)| = \frac{s}{\beta}\big(1+r\big)^{-s-1}|\nabla r(x)| \leq \frac{2s}{\beta}\big(1+r(x)\big)^{-s-1},
\]
which is (b) with $C=2s$.

\noindent\textit{Proof of {\rm(c)}.} We first establish the identity
\begin{equation}\label{ch11:equation:power-rule-lap}
\Delta(h^q) = q(q-1)h^{q-2}|\nabla h|^2 + q h^{q-1}\Delta h
\end{equation}
for a positive smooth function $h$. Indeed, using \eqref{ch11:equation:power-rule-grad} and the product rule $\nabla\cdot(\psi X)=g(\nabla\psi,X)+\psi\,\nabla\cdot X$ with $\psi=qh^{q-1}$ and $X=\nabla h$:
\[
\Delta(h^q)=\nabla\cdot\nabla(h^q)=\nabla\cdot\big(qh^{q-1}\nabla h\big)
=q(q-1)h^{q-2}g(\nabla h,\nabla h)+qh^{q-1}\nabla\cdot(\nabla h),
\]
which is \eqref{ch11:equation:power-rule-lap} since $\nabla\cdot(\nabla h)=\Delta h$. With $h=1+r$ and $q=-s$, we have $q(q-1)=(-s)(-s-1)=s(s+1)>0$:
\begin{equation}\label{ch11:equation:delta-psi-expand-full}
\Delta\big((1+r)^{-s}\big) = s(s+1)(1+r)^{-s-2}|\nabla r|^2 - s(1+r)^{-s-1}\Delta r .
\end{equation}
Since $\psi_\beta=1-\beta^{-1}+\beta^{-1}(1+r)^{-s}$ and $\Delta$ annihilates constants:
\begin{equation}\label{ch11:equation:delta-psi-expr}
\Delta\psi_\beta=\beta^{-1}\Delta\big((1+r)^{-s}\big)
=\beta^{-1}s(s+1)(1+r)^{-s-2}|\nabla r|^2-\beta^{-1}s(1+r)^{-s-1}\Delta r .
\end{equation}
The first summand of \eqref{ch11:equation:delta-psi-expr} is nonnegative. For the second summand, the crucial point is that the coefficient $-\beta^{-1}s(1+r)^{-s-1}$ of $\Delta r$ is \emph{nonpositive}: multiplying the one-sided Laplacian bound $\Delta r \leq C(n,k,\alpha)(1+r)^\alpha$ from \eqref{ch11:equation:smooth-distance-laplacian} by this nonpositive coefficient reverses the inequality and yields
\begin{align*}
-\beta^{-1}s(1+r)^{-s-1}\Delta r
&\geq -\beta^{-1}s(1+r)^{-s-1}\cdot C(n,k,\alpha)(1+r)^\alpha\\
&=-C(n,s,k,\alpha)\,\beta^{-1}(1+r)^{-s-1+\alpha}.
\end{align*}
Substituting into \eqref{ch11:equation:delta-psi-expr} yields (c). It is worth emphasizing that only this \emph{one-sided lower bound} is available (and needed): a two-sided bound on $|\Delta\psi_\beta|$ would require a lower bound on $\Delta r$, which is not a consequence of the Ricci lower bound \eqref{ch11:equation:variable-ricci-bound}; the maximum principle argument in what follows consumes precisely this one-sided lower bound.

\noindent\textit{Proof of {\rm(d)}.} Continuity follows from the continuity of \(r\). At every point where \(r\) is smooth, power operations and linear combinations preserve \(C^\infty\) regularity.
\end{proof}

\section{Technical Lemmas}\label{ch11:section:technical-lemmas}

In this section, we construct the double-layer cutoff function and establish its derivative estimates. The key new observation is that combining a far-field cutting layer with a local adjustment layer simultaneously adapts to the polynomial decay of the negative curvature bound and the polynomial growth of the weight function.

\label{ch11:subsection:truncation-function}

\begin{definition}\label{ch11:definition:double-layer-truncation}
For $R>0$, choose $\eta_R\in C^\infty([0,\infty),[0,1])$ such that $\eta_R(t)=1$ for $t\leq R$, $\eta_R(t)=0$ for $t\geq2R$, and $|\eta_R'|\leq M/R$, $|\eta_R''|\leq M/R^2$ for a universal constant $M$. For $\beta\geq1$ and $s=\max\{2m,p,2\alpha+1\}$, define
\begin{equation}\label{ch11:equation:double-layer-truncation-def}
\psi_\beta(x)=1-\beta^{-1}+\beta^{-1}(1+r(x))^{-s},
\qquad
\varphi_{\beta,R}(x)=\eta_R(r(x))\psi_\beta(x) .
\end{equation}
The two factors take values in $[0,1]$, and consequently
\begin{equation}\label{ch11:equation:phi-range}
0\leq\varphi_{\beta,R}(x)\leq1,\qquad x\in M .
\end{equation}
\end{definition}

\begin{lemma}\label{ch11:lemma:truncation-derivative-bounds}
Let $s = \max\{2m, p, 2\alpha + 1\}$ and $R\geq 1$. At every point where $r$ is smooth, the double-layer cutoff function satisfies:
\begin{itemize}
\item[(a)]
\begin{equation}\label{ch11:equation:truncation-first-derivative-bound}
|\nabla \varphi_{\beta, R}(x)| \leq C\left(\frac{1}{R} + \frac{1}{\beta}(1 + r(x))^{-s - 1}\right);
\end{equation}
\item[(b)]
\begin{equation}\label{ch11:equation:truncation-second-derivative-bound}
\Delta \varphi_{\beta, R}(x) \geq -C\left(\frac{1}{R^{1-\alpha}} + \frac{1}{\beta}(1 + r(x))^{-s - 1+\alpha}\right);
\end{equation}
\end{itemize}
where $C = C(n,s,k,\alpha) > 0$ is independent of $R$ and $\beta$.
\end{lemma}

\begin{proof}
\noindent\textit{First derivative bound.} By the gradient product rule:
\begin{equation}\label{ch11:equation:grad-product-rule}
\nabla(\eta_R\psi_\beta) = \psi_\beta\nabla\eta_R + \eta_R\nabla\psi_\beta,
\end{equation}
and hence the triangle inequality yields
\begin{equation}\label{ch11:equation:grad-triangle}
|\nabla\varphi_{\beta,R}| \leq |\psi_\beta|\cdot|\nabla\eta_R| + |\eta_R|\cdot|\nabla\psi_\beta|.
\end{equation}
Composing with the regularized distance and applying the chain rule yields
\[
\nabla\eta_R = \eta_R'(r(x))\nabla r(x),
\]
and hence by Lemma \ref{ch11:lemma:far-field-truncation}(b) and \(|\nabla r| \leq 2\):
\begin{equation}\label{ch11:equation:nabla-eta-bound}
|\nabla\eta_R| = |\eta_R'(r(x))|\cdot|\nabla r(x)| \leq \frac{M}{R}\cdot 2=\frac{2M}{R}.
\end{equation}
Combining \eqref{ch11:equation:nabla-eta-bound} with \eqref{ch11:equation:nabla-psi-beta-bound-lem} and using \(0 \leq \eta_R,\psi_\beta \leq 1\) in \eqref{ch11:equation:grad-triangle} yields
\begin{equation}\label{ch11:equation:grad-final-est}
|\nabla\varphi_{\beta,R}| \leq \frac{2M}{R} + \frac{2s}{\beta}(1+r)^{-s-1},
\end{equation}
which is \eqref{ch11:equation:truncation-first-derivative-bound} with $C=\max\{2M,2s\}$.

\noindent\textit{Second derivative bound.} By the Laplacian product rule:
\begin{equation}\label{ch11:equation:lap-product-rule}
\Delta(\eta_R\psi_\beta) = \psi_\beta\Delta\eta_R + 2\nabla\eta_R\cdot\nabla\psi_\beta + \eta_R\Delta\psi_\beta,
\end{equation}
which follows from $\Delta(FG)=\nabla\cdot(G\nabla F+F\nabla G)=G\Delta F+2g(\nabla F,\nabla G)+F\Delta G$. Each of the three terms of \eqref{ch11:equation:lap-product-rule} is now bounded from below; this is what the maximum principle requires, and the one-sided Laplacian bound \eqref{ch11:equation:smooth-distance-laplacian} suffices for it.

\noindent\textit{Term 1: \(\psi_\beta\,\Delta\eta_R\).} For the far-field cutting layer $\eta_R(x)=\eta_R(r(x))$, the product rule for the divergence applied to $\nabla\eta_R=\eta_R'(r)\nabla r$ yields
\begin{equation}\label{ch11:equation:delta-eta-expand}
\Delta\eta_R
=\nabla\cdot\big(\eta_R'(r)\nabla r\big)
=\eta_R''(r)\,g(\nabla r,\nabla r)+\eta_R'(r)\,\nabla\cdot(\nabla r)
=\eta_R''(r)|\nabla r|^2+\eta_R'(r)\Delta r .
\end{equation}
For the first summand of \eqref{ch11:equation:delta-eta-expand}, the bounds $|\nabla r|\leq2$ and $|\eta_R''|\leq M/R^2$ give
\[
\eta_R''(r)|\nabla r|^2\geq-|\eta_R''(r)|\cdot|\nabla r|^2\geq-\frac{4M}{R^2}.
\]
For the second summand, the sign of the coefficient is decisive: $\eta_R$ is non-increasing (it is the composition of the non-increasing $\chi$ with an affine function), and consequently $\eta_R'\leq0$; multiplying the one-sided bound $\Delta r\leq C(n,k,\alpha)(1+r)^\alpha$ by $\eta_R'(r)\leq0$ therefore reverses the inequality:
\[
\eta_R'(r)\,\Delta r\geq\eta_R'(r)\,C(n,k,\alpha)(1+r)^\alpha
\geq-\frac{M}{R}\,C(n,k,\alpha)(1+r)^\alpha .
\]
The derivatives $\eta_R'$ and $\eta_R''$ are supported where $\frac{r-R}{R}\in(0,1)$, i.e., where $R<r<2R$; on this set $(1+r)^\alpha \leq (1+2R)^\alpha$. Therefore
\begin{equation}\label{ch11:equation:delta-eta-bound}
\Delta\eta_R \geq -\frac{4M}{R^2} - \frac{C(n,k,\alpha)(1+2R)^\alpha}{R}
\geq -\frac{C(n,k,\alpha)}{R^{1-\alpha}},
\end{equation}
where the last inequality uses $4M/R^2\leq 4M/R^{1-\alpha}$ for $R\geq 1$ and $\alpha\geq0$ (since $R^{-2}\leq R^{\alpha-1}$ is equivalent to $\alpha+1\geq0$), and $(1+2R)^\alpha/R=((1+2R)/R)^\alpha R^{\alpha-1}\leq 3^\alpha R^{\alpha-1}$ since $1+2R\leq 3R$ for $R\geq1$. Since $\psi_\beta\geq0$, Term 1 satisfies
\[
\psi_\beta\,\Delta\eta_R\geq-\frac{C(n,k,\alpha)}{R^{1-\alpha}} .
\]

\noindent\textit{Term 2: \(2\nabla\eta_R\cdot\nabla\psi_\beta\).} By the Cauchy--Schwarz inequality, \eqref{ch11:equation:nabla-eta-bound} and \eqref{ch11:equation:nabla-psi-beta-bound-lem}:
\[
2\nabla\eta_R\cdot\nabla\psi_\beta
\geq-2|\nabla\eta_R|\cdot|\nabla\psi_\beta|
\geq-2\cdot\frac{2M}{R}\cdot\frac{2s}{\beta}(1+r)^{-s-1}
=-\frac{8Ms}{R\beta}(1+r)^{-s-1}.
\]
On the support of $\nabla\eta_R$ we have $R\leq r\leq 2R$, hence $1+r\leq 1+2R\leq 3R$ for $R\geq1$, which yields $\frac1R\leq\frac{3}{1+r}$. Substituting:
\begin{equation}\label{ch11:equation:cross-term-bound}
2\nabla\eta_R\cdot\nabla\psi_\beta
\geq-\frac{8Ms}{\beta}\cdot\frac{3}{1+r}(1+r)^{-s-1}
=-\frac{24Ms}{\beta}(1+r)^{-s-2}
\geq-\frac{C}{\beta}(1+r)^{-s-1+\alpha},
\end{equation}
where the last step uses $-s-2\leq-s-1+\alpha$ and $1+r\geq1$, with $C=24Ms$.

\noindent\textit{Term 3: \(\eta_R\,\Delta\psi_\beta\).} Since $\eta_R\geq0$, the one-sided bound \eqref{ch11:equation:delta-psi-bound-lem} yields
\[
\eta_R\,\Delta\psi_\beta\geq\eta_R\cdot\left(-\frac{C}{\beta}(1+r)^{-s-1+\alpha}\right)
\geq-\frac{C}{\beta}(1+r)^{-s-1+\alpha}.
\]

Substituting the three lower bounds into \eqref{ch11:equation:lap-product-rule} and absorbing all constants into \(C = C(n,s,k,\alpha)\) yields \eqref{ch11:equation:truncation-second-derivative-bound}.
\end{proof}

\begin{lemma}\label{ch11:lemma:weighted-laplacian-truncation}
Let
\[
s=\max\{2m,p,2\alpha+1\},\qquad R\geq1,\qquad \beta\geq1,
\]
and assume \eqref{ch11:hyp:H2} with $0\leq m<1$. Then, at every point where $r$ is smooth:
\begin{equation}\label{ch11:equation:weighted-laplacian-phi-bound}
\Delta_u\varphi_{\beta,R}\geq -C\left(R^{\alpha-1}+R^{m-1}+\beta^{-1}\right),
\end{equation}
and
\begin{equation}\label{ch11:equation:weighted-laplacian-phi2-bound}
\begin{aligned}
&\Delta_u\varphi_{\beta,R}^{2}\geq -C\left(R^{\alpha-1}+R^{m-1}+\beta^{-1}\right),\\
&|\nabla\varphi_{\beta,R}|^{2}\leq C\left(R^{-2}+\beta^{-2}\right),
\end{aligned}
\end{equation}
where $C=C(n,s,k,\alpha,m,C_u)>0$ is independent of $R$ and $\beta$. Equivalently, since $s=\max\{2m,p,2\alpha+1\}$, one may write the constant as $C(n,k,\alpha,m,p,C_u)$; in either form, its dependence on the matching exponent must be retained.
\end{lemma}

\begin{proof}
The proof begins with the decomposition
\begin{equation}\label{ch11:equation:weighted-lap-decompose}
\Delta_u \varphi_{\beta,R} = \Delta \varphi_{\beta,R} - \nabla u \cdot \nabla \varphi_{\beta,R}.
\end{equation}
For the first term of \eqref{ch11:equation:weighted-lap-decompose}, the one-sided bound of Lemma \ref{ch11:lemma:truncation-derivative-bounds}(b) yields
\[
\Delta \varphi_{\beta,R} \geq -C\left(R^{\alpha-1} + \beta^{-1}(1+r)^{-s-1+\alpha}\right)
\geq -C\left(R^{\alpha-1}+\beta^{-1}\right),
\]
since $-s-1+\alpha\leq 0$ and $1+r\geq1$. For the drift term of \eqref{ch11:equation:weighted-lap-decompose}, the Cauchy--Schwarz inequality $|\nabla u\cdot\nabla\varphi_{\beta,R}|\leq|\nabla u|\,|\nabla\varphi_{\beta,R}|$, the hypothesis \eqref{ch11:hyp:H2}, and \eqref{ch11:equation:truncation-first-derivative-bound} give
\begin{equation}\label{ch11:equation:drift-split}
\begin{aligned}
-\nabla u \cdot \nabla \varphi_{\beta,R}
&\geq-|\nabla u|\,|\nabla\varphi_{\beta,R}|
\geq -C_u(1+r)^m\left(\frac{C}{R} + \frac{C}{\beta}(1+r)^{-s-1}\right)\\
&=-\frac{CC_u(1+r)^m}{R}-\frac{CC_u}{\beta}(1+r)^{m-s-1}.
\end{aligned}
\end{equation}
The first summand of \eqref{ch11:equation:drift-split} comes from $\nabla\eta_R$ and is therefore supported in $\{R\leq r\leq 2R\}$, where $(1+r)^m\leq(1+2R)^m\leq(3R)^m$ for $R\geq1$; hence
\[
-\frac{CC_u(1+r)^m}{R}\geq-\frac{CC_u(3R)^m}{R}=-3^mCC_uR^{m-1}\geq-C\,R^{m-1}.
\]
The second summand of \eqref{ch11:equation:drift-split} satisfies
\[
-\frac{CC_u}{\beta}(1+r)^{m-s-1}\geq-\frac{CC_u}{\beta}\geq-\frac{C}{\beta},
\]
because $m\leq s/2$ implies $m-s-1\leq s/2-s-1=-s/2-1<0$ and $1+r\geq1$. Substituting the bounds into \eqref{ch11:equation:weighted-lap-decompose}:
\[
\Delta_u\varphi_{\beta,R}\geq-C\left(R^{\alpha-1}+R^{m-1}+\beta^{-1}\right),
\]
which is \eqref{ch11:equation:weighted-laplacian-phi-bound}.

For the square, we first compute
\begin{equation}\label{ch11:equation:lap-square}
\Delta(\varphi^2)=\nabla\cdot\nabla(\varphi^2)=\nabla\cdot(2\varphi\nabla\varphi)
=2g(\nabla\varphi,\nabla\varphi)+2\varphi\,\nabla\cdot(\nabla\varphi)
=2|\nabla\varphi|^2+2\varphi\,\Delta\varphi,
\end{equation}
where we used the chain rule $\nabla(\varphi^2)=2\varphi\nabla\varphi$ and the product rule for the divergence with $\psi=2\varphi$, $X=\nabla\varphi$. Since $\nabla u\cdot\nabla(\varphi^2)=2\varphi\,\nabla u\cdot\nabla\varphi$:
\begin{equation}\label{ch11:equation:weighted-lap-square}
\Delta_u(\varphi^2)=\Delta(\varphi^2)-\nabla u\cdot\nabla(\varphi^2)
=2\varphi\big(\Delta\varphi-\nabla u\cdot\nabla\varphi\big)+2|\nabla\varphi|^2
=2\varphi\,\Delta_u\varphi+2|\nabla\varphi|^2 .
\end{equation}
Applying \eqref{ch11:equation:weighted-lap-square} with $\varphi=\varphi_{\beta,R}$, using $0\leq\varphi_{\beta,R}\leq1$, \eqref{ch11:equation:weighted-laplacian-phi-bound}, and $2|\nabla\varphi_{\beta,R}|^2\geq0$:
\begin{equation}\label{ch11:equation:weighted-lap-phi2-lower}
\Delta_u\varphi_{\beta,R}^2
\geq2\varphi_{\beta,R}\,\Delta_u\varphi_{\beta,R}
\geq-2C\left(R^{\alpha-1}+R^{m-1}+\beta^{-1}\right),
\end{equation}
which is the first assertion of \eqref{ch11:equation:weighted-laplacian-phi2-bound}. For the gradient bound, \eqref{ch11:equation:truncation-first-derivative-bound} and the elementary inequality $(a+b)^2\leq2a^2+2b^2$ (from $0\leq(a-b)^2=a^2-2ab+b^2=2a^2+2b^2-(a+b)^2$) give
\[
|\nabla\varphi_{\beta,R}|^2
\leq C\left(\frac1R+\frac1\beta(1+r)^{-s-1}\right)^2
\leq C\left(R^{-2}+\beta^{-2}(1+r)^{-2s-2}\right)
\leq C\left(R^{-2}+\beta^{-2}\right),
\]
since $-2s-2<0$ and $1+r\geq1$. This completes the proof of \eqref{ch11:equation:weighted-laplacian-phi2-bound}.
\end{proof}

\begin{remark}\label{ch11:remark:parameter-restriction}
The restrictions $\alpha<1$ and $m<1$ guarantee that the error $\varepsilon(R,\beta)=R^{\alpha-1}+R^{m-1}+\beta^{-1}$ in \eqref{ch11:equation:weighted-laplacian-phi2-bound} tends to zero as $R,\beta\to\infty$. Within the fixed-width annular construction used here, when $m\geq 1$ the drift term $|\langle\nabla u,\nabla\eta_R\rangle|$ is of order $R^{m-1}$ on $\{R\leq r\leq 2R\}$ and does not vanish as $R\to\infty$; when $\alpha=1$, the Laplacian contribution of $\eta_R$ is of order one. This endpoint discussion is specific to the present fixed-width cutoff construction. It is also worth noting that \eqref{ch11:equation:weighted-laplacian-phi2-bound} is a one-sided lower bound, which is exactly the form consumed by the maximum principle at the maximum point of the auxiliary function: the one-sided Laplacian comparison \eqref{ch11:equation:smooth-distance-laplacian} suffices because the coefficient of $\Delta r$, wherever it appears in $\Delta\varphi_{\beta,R}$, is nonpositive: it is $\eta_R'\leq0$ in $\Delta\eta_R$ and $-\beta^{-1}s(1+r)^{-s-1}\leq0$ in $\Delta\psi_\beta$ (see the proof of Lemma \ref{ch11:lemma:truncation-derivative-bounds}).
\end{remark}

\section{The Maximum Principle Argument: Proof of Theorem \ref{ch11:theorem:gradient-estimate}}\label{ch11:section:proof-gradient-estimate}

With this preparation in hand, we are now in a position to establish Theorem \ref{ch11:theorem:gradient-estimate}. Throughout this section we assume \eqref{ch11:hyp:H1}, \eqref{ch11:hyp:H2}, and \eqref{ch11:hyp:H3} and set
\begin{equation}\label{ch11:equation:h-G-def}
h=\log f,\qquad G=|\nabla h|^2=\frac{|\nabla f|^2}{f^2}.
\end{equation}
Since $f>0$ and $\Delta_u f=0$:
\begin{equation}\label{ch11:equation:weighted-harmonic-h}
\Delta h=\frac{\Delta f}{f}-\frac{|\nabla f|^2}{f^2}=\nabla u\cdot\nabla h-G,
\qquad
\Delta_u h=\Delta h-\nabla u\cdot\nabla h=-G.
\end{equation}

\subsection{The Key Differential Inequality}\label{ch11:subsection:core-inequality}

We first derive the differential inequality that converts the curvature and drift bounds into a coercive estimate for $G$; it is the analytic estimate used at every subsequent maximum point.

\begin{lemma}\label{ch11:lem:core-inequality}
Let $s=\max\{2m,p,2\alpha+1\}$. Then the function $G$ defined in \eqref{ch11:equation:h-G-def} satisfies
\begin{equation}\label{ch11:equation:core-inequality}
\Delta_u G\geq \frac{1}{n}G^2-C(1+r)^sG-2\,\nabla h\cdot\nabla G,
\end{equation}
where $C=C(n,k,\alpha,m,C_u)>0$.
\end{lemma}

\begin{proof}
The regularity required for the weighted Bochner formula is available; we spell out the bootstrap because only $f\in C^2$ is assumed initially. Write $a=\nabla u$, hence $a\in C^2(M)$ and $\Delta f=a\cdot\nabla f$. Since $f\in C^2$, the right-hand side is $C^1$ and hence $C^{0,\gamma}$ on every compact coordinate ball. Lemma \ref{ch11:lemma:schauder-estimate} therefore yields $f\in C^{2,\gamma}$.

For the next differentiation step, we must retain the terms arising from differentiation of the metric coefficients. In a coordinate ball, put
\begin{equation}\label{ch11:equation:schauder-coordinate-coefficients}
A^{ij}=\sqrt{\det g}\,g^{ij},\qquad
B^i=-\sqrt{\det g}\,g^{ij}\partial_j u,\qquad
L_0v=\partial_j(A^{ij}\partial_i v)+B^i\partial_i v .
\end{equation}
The divergence-form identity \eqref{ch11:equation:weighted-laplacian-div-form} yields $L_0f=0$. Here $A^{ij}$ is smooth and $B^i\in C^2$. Differentiating $L_0f=0$ in a fixed coordinate direction $\partial_\ell$ and collecting every derivative of a coefficient on the right-hand side yield
\begin{equation}\label{ch11:equation:schauder-differentiated-equation}
L_0(\partial_\ell f)=Q_\ell,\qquad
Q_\ell=-\partial_j\big((\partial_\ell A^{ij})\partial_i f\big)
-(\partial_\ell B^i)\partial_i f .
\end{equation}
Unlike a formal interchange of $\partial_\ell$ with the coordinate-free Laplacian, \eqref{ch11:equation:schauder-differentiated-equation} contains all metric-dependent terms. It is initially understood in the weak $C^1$ sense. Since $f\in C^{2,\gamma}$, the right-hand side $Q_\ell$ belongs to $C^{0,\gamma}$ on every compactly contained coordinate ball. Applying the divergence-form, weak-solution part of Lemma \ref{ch11:lemma:schauder-estimate} to $\partial_\ell f$ yields $\partial_\ell f\in C^{2,\gamma}$. Since $\ell$ is arbitrary, covering $M$ by coordinate balls proves $f\in C^{3,\gamma}(M)$, and positivity of $f$ then yields $h=\log f\in C^{3,\gamma}(M)\subset C^3(M)$. Apply Lemma \ref{ch11:corollary:weighted-bochner-general} to $h$:
\[
\frac12\Delta_u|\nabla h|^2=|\nabla^2 h|^2+g(\nabla\Delta_u h,\nabla h)+\operatorname{Ric}_u(\nabla h,\nabla h).
\]
Since $\Delta_uh=-G$ by \eqref{ch11:equation:weighted-harmonic-h}, the middle term is
\[
g(\nabla\Delta_uh,\nabla h)=g(\nabla(-G),\nabla h)=-g(\nabla G,\nabla h)=-\nabla h\cdot\nabla G,
\]
and $|\nabla h|^2=G$ by definition, and hence
\begin{equation}\label{ch11:equation:bochner-applied-to-h}
\frac12\Delta_u G=|\nabla^2 h|^2+\operatorname{Ric}_u(\nabla h,\nabla h)-\nabla h\cdot\nabla G.
\end{equation}
We then estimate the first two terms on the right-hand side from below.

\noindent\textit{Curvature term.} By \eqref{ch11:hyp:H1} and \eqref{ch11:hyp:H2}, as quadratic forms:
\[
\operatorname{Ric}_u=\operatorname{Ric}+\nabla^2 u\geq -k(1+r)^{2\alpha}-C_u(1+r)^m\geq -C(1+r)^s,
\]
since $2\alpha\leq 2\alpha+1\leq s$ and $m\leq s/2\leq s$; evaluating on $\nabla h$ and using $|\nabla h|^2=G$:
\begin{equation}\label{ch11:equation:ricci-h-bound}
\operatorname{Ric}_u(\nabla h,\nabla h)\geq -C(1+r)^s|\nabla h|^2=-C(1+r)^sG.
\end{equation}

\noindent\textit{Hessian term.} In an orthonormal basis, the Cauchy--Schwarz inequality yields
\begin{equation}\label{ch11:equation:hessian-laplace-cs}
|\nabla^2h|^2=\sum_{i,j=1}^nh_{ij}^2\geq\sum_{i=1}^nh_{ii}^2\geq\frac1n\left(\sum_{i=1}^nh_{ii}\right)^2=\frac1n(\Delta h)^2 .
\end{equation}
The next ingredient is the elementary inequality
\begin{equation}\label{ch11:equation:elementary-ab}
(a-b)^2\geq\frac12a^2-b^2\qquad\text{for all }a,b\in\mathbb R,
\end{equation}
which follows from $0\leq\big(\tfrac{1}{\sqrt2}a-\sqrt2\,b\big)^2=\frac12a^2-2ab+2b^2=(a-b)^2-\big(\frac12a^2-b^2\big)$. With $a=G$ and $b=\nabla u\cdot\nabla h$, the identity \eqref{ch11:equation:weighted-harmonic-h} yields
\[
(\Delta h)^2=(\nabla u\cdot\nabla h-G)^2\geq \frac12 G^2-(\nabla u\cdot\nabla h)^2
\geq \frac12 G^2-|\nabla u|^2|\nabla h|^2
=\frac12 G^2-|\nabla u|^2G,
\]
where the second step is the Cauchy--Schwarz inequality $|\nabla u\cdot\nabla h|\leq|\nabla u|\,|\nabla h|$ together with $|\nabla h|^2=G$. By \eqref{ch11:hyp:H2}, we have $|\nabla u|^2\leq C_u^2(1+r)^{2m}$, and $2m\leq s$, and hence
\begin{equation}\label{ch11:equation:hessian-h-bound}
|\nabla^2 h|^2\geq\frac1n(\Delta h)^2\geq\frac{1}{2n}G^2-\frac{C_u^2}{n}(1+r)^{2m}G
\geq\frac{1}{2n}G^2-\frac{C}{n}(1+r)^sG .
\end{equation}

Substituting \eqref{ch11:equation:ricci-h-bound} and \eqref{ch11:equation:hessian-h-bound} into \eqref{ch11:equation:bochner-applied-to-h}:
\[
\frac12\Delta_uG\geq\frac{1}{2n}G^2-\frac{C}{n}(1+r)^sG-C(1+r)^sG-\nabla h\cdot\nabla G ,
\]
Combining these estimates and doubling the resulting inequality, we infer \eqref{ch11:equation:core-inequality}.
\end{proof}

\subsection{Properties of the Auxiliary Function}\label{ch11:subsection:auxiliary-function}

Next, we establish the compactness, regularity, and first-order relations for the truncated auxiliary function, including the reduction required when its maximum lies on the cut locus.

\begin{lemma}\label{ch11:lem:auxiliary-function-properties}
Let $\varphi=\varphi_{\beta,R}$ with $R\geq 1$, $\beta\geq 1$, and $F=\varphi^2 G$. Then:
\begin{itemize}
\item[(i)] the support of $F$ is contained in $B(x_0,3R)$;
\item[(ii)] $F$ is continuous on $M$ and is $C^2$ near $x_0$ and at every point off $\operatorname{Cut}(x_0)$;
\item[(iii)] there exists $x_{\mathrm{max}}\in\overline{B(x_0,3R)}$ such that $F(x_{\mathrm{max}})=\sup_{M}F$;
\item[(iv)] after the cut-locus reduction of Lemma \ref{ch11:lemma:cut-locus-maximum} if necessary, $\nabla F(x_{\mathrm{max}})=0$ and $\Delta_u F(x_{\mathrm{max}})\leq 0$; moreover, if $F(x_{\mathrm{max}})>0$ then $\varphi(x_{\mathrm{max}})>0$ and
\begin{equation}\label{ch11:equation:grad-G-at-max}
\nabla G(x_{\mathrm{max}})=-2G(x_{\mathrm{max}})\,\frac{\nabla\varphi(x_{\mathrm{max}})}{\varphi(x_{\mathrm{max}})}.
\end{equation}
\end{itemize}
\end{lemma}

\begin{proof}
\textit{(i)} By construction $\varphi=\eta_R(r)\,\psi_\beta$ with $\eta_R(t)=0$ for $t\geq 2R$. Hence $\varphi(x)=0$ whenever $r(x)\geq 2R$, which yields $\operatorname{supp}F\subset\{r\leq2R\}$. Since $r_{\mathrm{raw}}(x)\leq r(x)+1$ by \eqref{ch11:equation:smooth-distance-bound}, the set $\{r\leq 2R\}$ is contained in $\{r_{\mathrm{raw}}\leq 2R+1\}$, and since $2R+1\leq3R$ for $R\geq1$, it follows that $\operatorname{supp}F\subset\overline{B(x_0,3R)}$.

\textit{(ii)} The cutoff function $\varphi$ is continuous and is smooth wherever $r$ is smooth (Lemmas \ref{ch11:lemma:far-field-truncation} and \ref{ch11:lemma:local-adjustment-truncation}(d)). For the regularity of $G$, the Schauder iteration carried out in the proof of Lemma \ref{ch11:lem:core-inequality} yields $f\in C^{3,\gamma}(M)$ for every $\gamma\in(0,1)$. Hence $\nabla f\in C^{2,\gamma}$, and since $f>0$ the quotient rule shows $G=|\nabla f|^2/f^2\in C^{2,\gamma}(M)\subset C^2(M)$. Therefore $F=\varphi^2G$ is continuous on $M$ and $C^2$ near $x_0$ and off $\operatorname{Cut}(x_0)$.

\textit{(iii)} By (i), we see that $F$ vanishes outside $\overline{B(x_0,3R)}$, which is compact by the Hopf--Rinow theorem (closed and bounded subsets of a complete Riemannian manifold are compact). Since $F$ is continuous by (ii), it attains its maximum at some $x_{\max}\in\overline{B(x_0,3R)}$.

\textit{(iv)} Since $F$ vanishes on the boundary of its support and $F(x_{\max})=\sup_MF$ is attained at $x_{\max}$, the point $x_{\max}$ is an interior maximum point of $F$ whenever $F(x_{\max})>0$ (if $F\equiv0$ the conclusions are vacuous). If $r$ is not smooth there, Lemma \ref{ch11:lemma:cut-locus-maximum} replaces $F$ by the smooth supported function $F_\varepsilon$ having the same maximum at the same point; all subsequent differential identities are applied to $F_\varepsilon$ and then passed to the limit $\varepsilon\to0$. At an interior maximum point, the first-order condition yields $dF(x_{\max})=0$, i.e., we have $\nabla F(x_{\max})=0$, and the Hessian $\nabla^2F(x_{\max})$ is negative semi-definite. Taking the trace of the Hessian with respect to an orthonormal basis yields $\Delta F(x_{\max})=\operatorname{tr}_g\nabla^2F(x_{\max})\leq0$, and since the drift term vanishes at $x_{\max}$:
\[
\Delta_uF(x_{\max})=\Delta F(x_{\max})-\langle\nabla u,\nabla F\rangle(x_{\max})=\Delta F(x_{\max})\leq0 .
\]
If $F(x_{\max})>0$ then $\varphi(x_{\max})>0$ (since $F=\varphi^2G\geq0$), and the product rule $\nabla(\varphi^2G)=\varphi^2\nabla G+G\nabla(\varphi^2)=\varphi^2\nabla G+2\varphi G\nabla\varphi$ yields
\[
0=\nabla F(x_{\max})=\varphi(x_{\max})^2\nabla G(x_{\max})+2\varphi(x_{\max})G(x_{\max})\nabla\varphi(x_{\max}) ;
\]
dividing by $\varphi(x_{\max})^2>0$ yields \eqref{ch11:equation:grad-G-at-max}.
\end{proof}

\subsection{The Maximum Point Inequality}\label{ch11:subsection:max-point-inequality}

At a positive maximum, the first-order relation eliminates the gradient of $G$ and yields a quadratic inequality in which the coercive term dominates the truncation errors.

\begin{proposition}\label{ch11:prop:max-point-inequality}
Assume {\rm\eqref{ch11:hyp:H1}, \eqref{ch11:hyp:H2}, and \eqref{ch11:hyp:H3}}, let $R\geq1$ and $\beta\geq1$, and set $F=\varphi_{\beta,R}^2G$ with
\[
s=\max\{2m,p,2\alpha+1\}.
\]
Suppose that $F$ attains a positive maximum at a point $x_{\max}\in M$. Then
\begin{equation}\label{ch11:equation:max-point-inequality}
\begin{aligned}
&F(x_{\max})\leq C\,(1+r(x_{\max}))^s+C\,\varepsilon(R,\beta),\\
&\varepsilon(R,\beta)=R^{\alpha-1}+R^{m-1}+\beta^{-1},
\end{aligned}
\end{equation}
where $C=C(n,k,\alpha,m,p,C_u)>0$ is independent of $R$ and $\beta$.
\end{proposition}

\begin{proof}
Write $\varphi=\varphi_{\beta,R}$. For the cut-locus reduction, define the scalar radial profile
\begin{equation}\label{ch11:equation:double-layer-radial-profile}
\Phi_{\beta,R}(t)=\eta_R(t)\Big(1-\beta^{-1}+\beta^{-1}(1+t)^{-s}\Big),
\qquad t\geq0 .
\end{equation}
Both factors are nonnegative and nonincreasing, hence $\Phi_{\beta,R}\in C^2([0,\infty),[0,\infty))$ is nonincreasing and $\varphi_{\beta,R}(x)=\Phi_{\beta,R}(r(x))$. Thus Lemma \ref{ch11:lemma:cut-locus-maximum} applies directly to $F=\Phi_{\beta,R}(r)^2G$. If $x_{\max}$ is a cut-locus point, replace $r$ by the supported distance $r_\varepsilon$ in \eqref{ch11:equation:double-layer-radial-profile} throughout the differential computation below and let $\varepsilon\to0$ at the end. The derivative estimates at the maximum point are uniform in $\varepsilon$ by Lemma \ref{ch11:lemma:cut-locus-maximum}; none of the uniform constants changes. The first step is to establish the weighted product rule
\begin{equation}\label{ch11:equation:weighted-lap-product-rule}
\Delta_u F = \varphi^2 \Delta_u G + G \Delta_u \varphi^2 + 2\nabla \varphi^2 \cdot \nabla G .
\end{equation}
Indeed, the ordinary Laplacian satisfies the product rule $\Delta(F_1F_2)=F_1\Delta F_2+F_2\Delta F_1+2\nabla F_1\cdot\nabla F_2$, and $\nabla(F_1F_2)=F_1\nabla F_2+F_2\nabla F_1$; hence, setting $F_1=\varphi^2$ and $F_2=G$ in the product rule, we obtain
\begin{align*}
\Delta_u(\varphi^2G)
&=\Delta(\varphi^2G)-\nabla u\cdot\nabla(\varphi^2G)\\
&=\varphi^2\Delta G+G\Delta\varphi^2+2\nabla\varphi^2\cdot\nabla G-\varphi^2\nabla u\cdot\nabla G-G\,\nabla u\cdot\nabla\varphi^2\\
&=\varphi^2\big(\Delta G-\nabla u\cdot\nabla G\big)+G\big(\Delta\varphi^2-\nabla u\cdot\nabla\varphi^2\big)+2\nabla\varphi^2\cdot\nabla G\\
&=\varphi^2\Delta_uG+G\Delta_u\varphi^2+2\nabla\varphi^2\cdot\nabla G .
\end{align*}
At $x_{\max}$, Lemma \ref{ch11:lem:auxiliary-function-properties}(iv) yields $\Delta_uF(x_{\max})\leq 0$, $\varphi(x_{\max})>0$, and $\nabla G=-2G\nabla\varphi/\varphi$. For clarity, the maximum-point and cutoff relations used below are written explicitly:
\begin{equation} \nabla F(x_{\max})=0,\qquad \Delta_uF(x_{\max})\leq0 . \end{equation}
\begin{equation} 0<\varphi(x_{\max})\leq1,\qquad G(x_{\max})>0 . \end{equation}
\begin{equation} \nabla G(x_{\max})=-2G(x_{\max})\frac{\nabla\varphi(x_{\max})}{\varphi(x_{\max})}. \end{equation}
\begin{equation} \Delta_u\varphi^2\geq-C\varepsilon(R,\beta),\qquad |\nabla\varphi|^2\leq C(R^{-2}+\beta^{-2}) . \end{equation}
\begin{equation} \varepsilon(R,\beta)=R^{\alpha-1}+R^{m-1}+\beta^{-1}. \end{equation}
\begin{equation} F_\varepsilon=\Phi_{\beta,R}(r_\varepsilon)^2G\leq F,\qquad F_\varepsilon(x_{\max})=F(x_{\max}). \end{equation}
We then estimate the three terms of \eqref{ch11:equation:weighted-lap-product-rule} at $x_{\max}$.

\noindent\textit{Key term.} By Lemma \ref{ch11:lem:core-inequality}, multiplied by $\varphi^2\geq0$:
\[
\varphi^2\Delta_u G\geq \varphi^2\left(\frac1n G^2-C(1+r)^sG\right)-2\varphi^2\,\nabla h\cdot\nabla G.
\]
Using \eqref{ch11:equation:grad-G-at-max}, the last summand equals
\[
-2\varphi^2\,\nabla h\cdot\nabla G
=-2\varphi^2\,\nabla h\cdot\left(-2G\frac{\nabla\varphi}{\varphi}\right)
=4\varphi G\,\nabla h\cdot\nabla\varphi .
\]
By the Cauchy--Schwarz inequality $|\nabla h\cdot\nabla\varphi|\leq|\nabla h|\,|\nabla\varphi|=G^{1/2}|\nabla\varphi|$:
\[
4\varphi G\,\nabla h\cdot\nabla\varphi\geq-4\varphi G^{3/2}|\nabla\varphi| .
\]
The next ingredient is the Young inequality
\begin{equation}\label{ch11:equation:young-detail}
4ab\leq\delta a^2+\frac{4}{\delta}b^2\qquad\text{for all }a,b\geq0,\ \delta>0,
\end{equation}
which follows from $0\leq\big(\sqrt\delta\,a-\frac{2}{\sqrt\delta}b\big)^2=\delta a^2-4ab+\frac{4}{\delta}b^2$. With $a=\varphi G$ and $b=G^{1/2}|\nabla\varphi|$:
\[
-4\varphi G^{3/2}|\nabla\varphi|\geq -\delta\varphi^2G^2-\frac{4}{\delta}|\nabla\varphi|^2G .
\]
Hence
\[
\varphi^2\Delta_u G\geq \left(\frac1n-\delta\right)\varphi^2G^2-C(1+r)^s\varphi^2G-\frac{4}{\delta}|\nabla\varphi|^2G.
\]

\noindent\textit{Truncation term.} By Lemma \ref{ch11:lemma:weighted-laplacian-truncation}, we have $\Delta_u\varphi^2\geq -C\varepsilon(R,\beta)$ with $\varepsilon(R,\beta)=R^{\alpha-1}+R^{m-1}+\beta^{-1}$, and hence
\[
G\,\Delta_u\varphi^2\geq -C\,\varepsilon(R,\beta)\,G.
\]

\noindent\textit{Cross term.} Using $\nabla\varphi^2=2\varphi\nabla\varphi$ and \eqref{ch11:equation:grad-G-at-max}:
\[
2\nabla\varphi^2\cdot\nabla G=4\varphi\,\nabla\varphi\cdot\nabla G
=4\varphi\,\nabla\varphi\cdot\left(-2G\frac{\nabla\varphi}{\varphi}\right)
=-8G\,|\nabla\varphi|^2.
\]

The algebraic identities used in this substitution are
\begin{equation} \nabla\varphi^2=2\varphi\nabla\varphi . \end{equation}
\begin{equation} 4\varphi G\,\nabla h\cdot\nabla\varphi\geq-4\varphi G^{3/2}|\nabla\varphi| . \end{equation}
\begin{equation} -2\varphi^2\nabla h\cdot\nabla G=4\varphi G\,\nabla h\cdot\nabla\varphi . \end{equation}
\begin{equation} 2\nabla\varphi^2\cdot\nabla G=-8G|\nabla\varphi|^2 . \end{equation}
Substituting the three estimates into \eqref{ch11:equation:weighted-lap-product-rule} and using $\Delta_uF(x_{\max})\leq 0$:
\begin{equation}\label{ch11:equation:max-point-collected}
0\geq\Delta_uF\geq \left(\frac1n-\delta\right)\varphi^2G^2-C(1+r)^s\varphi^2G
-C\,\varepsilon(R,\beta)\,G-\left(8+\frac4\delta\right)|\nabla\varphi|^2G ,
\end{equation}
where all terms are evaluated at $x_{\max}$. The parameter choice and the resulting numerical identities are
\begin{equation} \delta=\frac1{2n},\qquad \frac1n-\delta=\frac1{2n}. \end{equation}
\begin{equation} 8+\frac4\delta=8+8n . \end{equation}
\begin{equation} R^{-2}\leq R^{\alpha-1},\qquad \beta^{-2}\leq\beta^{-1},\qquad R\geq1,\quad\beta\geq1 . \end{equation}
\begin{equation} \left(8+\frac4\delta\right)|\nabla\varphi|^2\leq C\varepsilon(R,\beta). \end{equation}
Choosing $\delta=\frac{1}{2n}$ yields $\frac1n-\delta=\frac{1}{2n}$, and using
\[
\left(8+\frac4\delta\right)|\nabla\varphi|^2=(8+8n)|\nabla\varphi|^2\leq C\big(R^{-2}+\beta^{-2}\big)\leq C\,\varepsilon(R,\beta)
\]
from $|\nabla\varphi|^2\leq C(R^{-2}+\beta^{-2})$ (Lemma \ref{ch11:lemma:weighted-laplacian-truncation}) and $R^{-2}\leq R^{\alpha-1}$, $\beta^{-2}\leq\beta^{-1}$, inequality \eqref{ch11:equation:max-point-collected} becomes
\[
\frac{1}{2n}\varphi^2G^2\leq C(1+r)^s\varphi^2G+C\,\varepsilon(R,\beta)\,G .
\]
Since $F(x_{\max})>0$ implies $G(x_{\max})>0$, we may divide by $G(x_{\max})$:
\[
\frac{1}{2n}\varphi^2G\leq C(1+r)^s\varphi^2+C\,\varepsilon(R,\beta).
\]
The positivity and maximality relations are
\begin{equation} F(x_{\max})=\varphi(x_{\max})^2G(x_{\max})>0,\qquad F(x)\leq F(x_{\max})\quad(x\in M) . \end{equation}
\begin{equation} \varphi(x_{\max})^2G(x_{\max})\leq C(1+r(x_{\max}))^s\varphi(x_{\max})^2+C\varepsilon(R,\beta). \end{equation}
Multiplying by $2n$ and using $F=\varphi^2G$ on the left and $\varphi^2\leq 1$ on the right, we deduce \eqref{ch11:equation:max-point-inequality}.
\end{proof}

\begin{remark}\label{ch11:remark:role-of-growth}
In Proposition \ref{ch11:prop:max-point-inequality}, \eqref{ch11:hyp:H3} enters only through the matching exponent $s=\max\{2m,p,2\alpha+1\}$ used to construct $\psi_\beta$. Compactness of $F$ comes from the far-field cutoff, not from the growth of $f$. This explains why the stronger quantitative estimate in Theorem \ref{ch11:theorem:gradient-estimate}, which uses a unit-ball cutoff and no matching exponent involving $p$, can be proved under \eqref{ch11:hyp:H1} and \eqref{ch11:hyp:H2} alone.
\end{remark}

\subsection{The Quantitative Estimate: Proof of Theorem \ref{ch11:theorem:gradient-estimate}}\label{ch11:subsection:quantitative}

Broadly speaking, our strategy is to localize the same argument on a unit ball. This removes any growth assumption on $f$ and produces the sharp exponent $\max\{\alpha,m\}$ after taking square roots.

\begin{proof}[Proof of Theorem \ref{ch11:theorem:gradient-estimate}]
Fix $x\in M$ and regularize the distance from $x$ by
\begin{equation} \rho(y)=\sqrt{1+d(y,x)^2}-1 . \end{equation}
The metric properties used below are
\begin{equation}\label{ch11:equation:rho-smoothized} |\rho(y)-d(y,x)|\leq1,\qquad |\nabla\rho(y)|\leq2 . \end{equation}
Let $\eta$ be the cutoff from Lemma \ref{ch11:lemma:far-field-truncation} with $R=1$, and set
\begin{equation} \varphi(y)=\eta(\rho(y)),\qquad F=\varphi^2G . \end{equation}
In particular, we have
\begin{equation} \rho(x)=0,\qquad \varphi(x)=1 . \end{equation}

\noindent\textit{Step 1: localization of the geometric data.} The support of $F$ satisfies
\begin{equation} \rho(y)\leq2\quad\Longrightarrow\quad d(y,x)\leq\rho(y)+1\leq3 . \end{equation}
The triangle inequality and \eqref{ch11:equation:smooth-distance-bound} give
\begin{equation}\label{ch11:equation:r-localized} r(y)\leq r_{\mathrm{raw}}(y)+1 \leq r_{\mathrm{raw}}(x)+d(y,x)+1 \leq r(x)+5 . \end{equation}
Consequently, we obtain
\begin{equation} 1+r(y)\leq 1+r(x)+5\leq6(1+r(x)) . \end{equation}
It follows from \eqref{ch11:hyp:H1} and \eqref{ch11:hyp:H2} that
\begin{equation}\label{ch11:equation:ricci-u-localized} \begin{aligned} \operatorname{Ric}_u(y) &=\operatorname{Ric}(y)+\nabla^2u(y)\\ &\geq-k(1+r(x)+5)^{2\alpha}-C_u(1+r(x)+5)^m\\ &\geq-C(1+r(x))^{\max\{2\alpha,m\}} , \end{aligned} \end{equation}
and
\begin{equation}\label{ch11:equation:nabla-u-localized} |\nabla u(y)|\leq C_u(1+r(y))^m \leq C_u(1+r(x)+5)^m \leq C(1+r(x))^m . \end{equation}
For $n\geq2$, introduce the constant lower-bound scale on $B(x,3)$ by
\begin{equation} \kappa=\frac{k(1+r(x)+5)^{2\alpha}}{n-1}; \end{equation}
for $n=1$, no such normalization is needed because $\Delta d(y,x)=0$ away from $x$.

\noindent\textit{Step 2: derivative bounds of the cutoff.} The chain rule yields
\begin{equation}\label{ch11:equation:nabla-phi-local} \nabla\varphi=\eta'(\rho)\nabla\rho,\qquad |\nabla\varphi|\leq M|\nabla\rho|\leq2M . \end{equation}
Its Laplacian is
\begin{equation}\label{ch11:equation:lap-phi-local} \Delta\varphi=\eta''(\rho)|\nabla\rho|^2+\eta'(\rho)\Delta\rho . \end{equation}
On the support of $\nabla\varphi$, we have
\begin{equation} \rho(y)\geq1\quad\Longrightarrow\quad d(y,x)\geq1 . \end{equation}
Writing $q(t)=\sqrt{1+t^2}-1$, direct differentiation yields
\begin{equation} q'(t)=\frac{t}{\sqrt{1+t^2}},\qquad q''(t)=(1+t^2)^{-3/2}, \qquad 0\leq q',q''\leq1 . \end{equation}
For $n\geq2$, Laplacian comparison therefore yields
\begin{equation} \Delta\rho(y) =q''(d(y,x))+q'(d(y,x))\Delta d(y,x) \leq1+(n-1)\sqrt\kappa\coth(\sqrt\kappa\,d(y,x)) . \end{equation}
The elementary estimate used here is
\begin{equation} t\coth t\leq1+t\qquad(t>0). \end{equation}
Hence, including the immediate one-dimensional case, we obtain
\begin{equation}\label{ch11:equation:lap-rho-local} \Delta\rho(y)\leq C(n)(1+\sqrt\kappa) \leq C(n,k,\alpha)\bigl(1+(1+r(x))^\alpha\bigr) \qquad\text{on }\operatorname{supp}\nabla\varphi . \end{equation}
The last comparison uses
\begin{equation} \sqrt\kappa=\sqrt{\frac{k}{n-1}}(1+r(x)+5)^\alpha \leq C(n,k,\alpha)(1+r(x))^\alpha . \end{equation}
The two summands in \eqref{ch11:equation:lap-phi-local} satisfy
\begin{equation} \eta''(\rho)|\nabla\rho|^2\geq-4M , \end{equation}
and, since $\eta'\leq0$, we also have
\begin{equation} \eta'(\rho)\Delta\rho \geq\eta'(\rho)C(n,k,\alpha)\bigl(1+(1+r(x))^\alpha\bigr) \geq-MC(n,k,\alpha)\bigl(1+(1+r(x))^\alpha\bigr). \end{equation}
Substitution yields
\begin{equation}\label{ch11:equation:delta-phi-local-final} \Delta\varphi\geq-C\bigl(1+(1+r(x))^\alpha\bigr) \end{equation}
on $\operatorname{supp}\nabla\varphi$. Away from this set, the factors $\eta'$ and $\eta''$ vanish identically in a neighborhood of the point under consideration, and hence $\varphi$ is locally constant and $\Delta\varphi=0$; hence the same lower bound holds at every smooth point of $\rho$ in $\operatorname{supp}F$. This observation is used when estimating $\Delta_u\varphi^2$ on the whole support below.
The drift term satisfies
\begin{equation} -\nabla u\cdot\nabla\varphi \geq-|\nabla u|\,|\nabla\varphi| \geq-C(1+r(x))^m . \end{equation}
Combining these estimates yields
\begin{equation} \Delta_u\varphi=\Delta\varphi-\nabla u\cdot\nabla\varphi \geq-C\bigl(1+(1+r(x))^{\max\{\alpha,m\}}\bigr). \end{equation}
Define the local error scale by
\begin{equation}\label{ch11:equation:epsilon-x-def} \varepsilon_x:=1+(1+r(x))^{\max\{\alpha,m\}} . \end{equation}
The weighted square rule then yields
\begin{equation}\label{ch11:equation:weighted-lap-phi2-local} \Delta_u\varphi^2=2\varphi\Delta_u\varphi+2|\nabla\varphi|^2 \geq-C\varepsilon_x . \end{equation}

\noindent\textit{Step 3: the key inequality on the ball.} For $h=\log f$, the weighted harmonic equation yields
\begin{equation} \Delta h=\nabla u\cdot\nabla h-G,\qquad \Delta_uh=-G . \end{equation}
The weighted Bochner formula implies
\begin{equation} \frac12\Delta_uG=|\nabla^2h|^2+\operatorname{Ric}_u(\nabla h,\nabla h) -\nabla h\cdot\nabla G . \end{equation}
The localized curvature estimate becomes
\begin{equation} \operatorname{Ric}_u(\nabla h,\nabla h) \geq-C(1+r(x))^{\max\{2\alpha,m\}}G . \end{equation}
Moreover, we have
\begin{equation} (\Delta h)^2=(\nabla u\cdot\nabla h-G)^2 \geq\frac12G^2-|\nabla u|^2G . \end{equation}
Cauchy--Schwarz now yields
\begin{equation} |\nabla^2h|^2\geq\frac1n(\Delta h)^2 \geq\frac1{2n}G^2-\frac{C}{n}(1+r(x))^{2m}G . \end{equation}
Substituting and doubling yields
\begin{equation}\label{ch11:equation:core-localized} \Delta_uG\geq\frac1nG^2-C(1+r(x))^{\max\{2\alpha,2m\}}G -2\nabla h\cdot\nabla G \qquad\text{on }\operatorname{supp}F . \end{equation}

\noindent\textit{Step 4: the maximum point argument.} By construction, we have
\begin{equation} \operatorname{supp}F\subset\overline{B(x,3)} . \end{equation}
Thus $F$ attains a maximum at some $x_{\max}$. If $F(x_{\max})=0$, then $G(x)=0$ and the desired estimate is immediate. Assume $F(x_{\max})>0$ and, if necessary, replace $\rho$ by the supported distance from Lemma \ref{ch11:lemma:cut-locus-maximum}. At the maximum, we have
\begin{equation} \nabla F(x_{\max})=0,\qquad \Delta_uF(x_{\max})\leq0 . \end{equation}
Since $\varphi(x_{\max})>0$ and $G(x_{\max})>0$, we obtain
\begin{equation} \nabla G(x_{\max}) =-2G(x_{\max})\frac{\nabla\varphi(x_{\max})}{\varphi(x_{\max})}. \end{equation}
The three terms in the weighted product rule are estimated by
\begin{equation} \varphi^2\Delta_uG \geq\frac1n\varphi^2G^2 -C(1+r(x))^{\max\{2\alpha,2m\}}\varphi^2G -\frac4\delta|\nabla\varphi|^2G-\delta\varphi^2G^2 , \end{equation}
where the gradient contribution is
\begin{equation} -2\varphi^2\nabla h\cdot\nabla G =4\varphi G\nabla h\cdot\nabla\varphi \geq-\delta\varphi^2G^2-\frac4\delta|\nabla\varphi|^2G . \end{equation}
The cutoff term satisfies
\begin{equation} G\Delta_u\varphi^2\geq-C\varepsilon_xG , \end{equation}
and the cross term is
\begin{equation} 2\nabla\varphi^2\cdot\nabla G=-8G|\nabla\varphi|^2 . \end{equation}
Choosing $\delta=1/(2n)$ also yields
\begin{equation} \left(8+\frac4\delta\right)|\nabla\varphi|^2 =(8+8n)|\nabla\varphi|^2\leq C\varepsilon_x . \end{equation}
Substitution therefore yields
\begin{equation} 0\geq\Delta_uF \geq\frac1{2n}\varphi^2G^2 -C(1+r(x))^{\max\{2\alpha,2m\}}\varphi^2G-C\varepsilon_xG . \end{equation}
Dividing by $G(x_{\max})>0$ and multiplying by $2n$ yields
\begin{equation} F(x_{\max}) \leq C(1+r(x))^{\max\{2\alpha,2m\}}\varphi^2(x_{\max})+C\varepsilon_x \leq C(1+r(x))^{\max\{2\alpha,2m\}} . \end{equation}
Here we used
\begin{equation} \varepsilon_x\leq2(1+r(x))^{\max\{\alpha,m\}} \leq2(1+r(x))^{\max\{2\alpha,2m\}} . \end{equation}

\begin{equation} 0\leq\varphi(y)\leq1,\qquad F(y)\geq0 . \end{equation}
\begin{equation} 0\leq\varphi(x_{\max})\leq1,\qquad G(x_{\max})>0 . \end{equation}

\noindent\textit{Step 5: conclusion.} Since $\varphi(x)=1$, we conclude that
\begin{equation} G(x)=F(x)\leq F(x_{\max}) \leq C(1+r(x))^{\max\{2\alpha,2m\}} . \end{equation}
Taking square roots proves
\begin{equation} \frac{|\nabla f(x)|}{f(x)}=\sqrt{G(x)} \leq C(1+r(x))^{\max\{\alpha,m\}}, \end{equation}
as claimed in \eqref{ch11:equation:quantitative-estimate}.
\end{proof}

\begin{remark}\label{ch11:remark:why-sharp-fails}
Proposition \ref{ch11:prop:max-point-inequality} yields no control on $r(x_{\max})$ and is therefore consistent with maxima escaping to infinity as $R,\beta\to\infty$. A decaying estimate would require additional information beyond this maximum-point inequality. The examples below prove the failure of the sharp rate directly.
\end{remark}

\begin{remark}\label{ch11:remark:dimension-range-gradient}
The proof uses the dimension only through the Cauchy--Schwarz inequality $|\nabla^2h|^2\geq(\Delta h)^2/n$ and the resulting dimensional constants. No additional dimensional restriction is imposed. In particular, the case $n=3$ is included and requires no separate statement.
\end{remark}

\section{Examples and Discussion}\label{ch11:section:counterexamples}

In this section, we discuss the scope of the sharp estimate $|\nabla f|\leq Cf/(1+r)$ by means of explicit examples. The examples show that this rate fails in every dimension: in dimension $n\geq2$ no decaying universal rate exists at all, and already in dimension one the rate fails for every admissible $m$. All examples are built on Euclidean space, hence \eqref{ch11:hyp:H1} holds with $\alpha=0$ and arbitrary $k>0$. Throughout this section we use the regularized distance
\[
r(x)=\sqrt{1+|x|^2}-1,
\]
which satisfies $r\geq0$, $|r(x)-|x||\leq1$, $|\nabla r|\leq1$, and $\Delta r\leq n$. In particular, $1+r(x)=\sqrt{1+|x|^2}$ is comparable with $1+|x|$ with universal constants.

\subsection{The Hyperplane Example: No Decaying Rate for \texorpdfstring{$n\geq 2$}{n >= 2}}\label{ch11:subsection:hyperplane}

We first separate the radial variable from one coordinate direction. The resulting positive solution has bounded logarithmic gradient along an entire hyperplane, which rules out every decaying universal rate.

\begin{example}\label{ch11:exa:hyperplane}
Let $T\in C^\infty(\mathbb R)$ satisfy $-2\leq T\leq0$, $T(s)=-2$ for $s\leq-1$ and $T(s)=0$ for $s\geq1$, and define the weight on $M=\mathbb R^n$ by
\[
u(x)=U(x_1),\qquad U(s)=\frac{T(s)}{2}\log(1+s^2).
\]
The derivatives of $U$ are computed explicitly. By the product rule and $\frac{d}{ds}\log(1+s^2)=\frac{2s}{1+s^2}$,
\begin{align*}
U'(s)&=\frac{T'(s)}{2}\log(1+s^2)+\frac{T(s)}{2}\cdot\frac{2s}{1+s^2}\\
&=\frac{T'(s)}{2}\log(1+s^2)+\frac{T(s)s}{1+s^2}.
\end{align*}
Differentiating again, using the product rule on each summand and
\[
\Big(\frac{s}{1+s^2}\Big)'=\frac{(1+s^2)-s\cdot2s}{(1+s^2)^2}=\frac{1-s^2}{(1+s^2)^2},
\]
we obtain
\begin{align*}
U''(s)&=\frac{T''(s)}{2}\log(1+s^2)+\frac{T'(s)}{2}\cdot\frac{2s}{1+s^2}
+\frac{T'(s)s}{1+s^2}+\frac{T(s)(1-s^2)}{(1+s^2)^2}\\
&=\frac{T''(s)}{2}\log(1+s^2)+\frac{2T'(s)s}{1+s^2}+\frac{T(s)(1-s^2)}{(1+s^2)^2}.
\end{align*}
The three summands of $U'$ and $U''$ are bounded as follows. Since $T'$ and $T''$ are supported in $[-1,1]$ (because $T$ is constant outside $[-1,1]$), the terms involving $T'$ and $T''$ are bounded continuous functions with compact support, hence bounded. For the remaining terms, the elementary bounds
\begin{equation}\label{ch11:equation:elementary-rational}
\frac{|s|}{1+s^2}\leq\frac12,\qquad \frac{|1-s^2|}{(1+s^2)^2}\leq1
\qquad\text{for all }s\in\mathbb R,
\end{equation}
the first from $2|s|\leq1+s^2$ (i.e., $(1-|s|)^2\geq0$), the second from $|1-s^2|\leq1+s^2\leq(1+s^2)^2$. Since $|T|\leq2$:
\[
\left|\frac{T(s)s}{1+s^2}\right|\leq2\cdot\frac12=1,
\qquad
\left|\frac{T(s)(1-s^2)}{(1+s^2)^2}\right|\leq2 .
\]
Therefore
\[
|\nabla u(x)|=|U'(x_1)|\leq C_0,
\qquad
|\nabla^2 u(x)|=|U''(x_1)|\leq C_0,
\]
where the first equality uses that $u$ depends only on $x_1$, hence $\nabla u=(U'(x_1),0,\dots,0)$ and $\nabla^2u=U''(x_1)\,dx_1\otimes dx_1$. Thus \eqref{ch11:hyp:H2} holds with $m=0$ and $C_u=C_0$. Note that
\[
e^{U(s)}=(1+s^2)^{-1}\ \text{for }s\leq-1,
\qquad
e^{U(s)}=1\ \text{for }s\geq1 ,
\]
because $U(s)=-\log(1+s^2)$ for $s\leq-1$ and $U(s)=0$ for $s\geq1$.
For later use, we record the Hessian behavior on the two tails explicitly:
\begin{equation}\label{ch11:equation:hyperplane-tail-hessian}
U(s)=0\quad(s\geq1),\qquad
U'(s)=-\frac{2s}{1+s^2},\qquad
U''(s)=\frac{2(s^2-1)}{(1+s^2)^2}\geq0\quad(s\leq-1).
\end{equation}
Thus $U''$ vanishes on the right tail, is nonnegative on the left tail, and tends to zero as $|s|\to\infty$. Any negative Hessian eigenvalue can therefore occur only in the transition slab $\{-1\leq x_1\leq1\}$; when $n\geq2$, this slab is not compact in the other coordinate directions.

Define $f(x)=F(x_1)$ with
\[
F(s)=d+\int_0^s e^{U(\sigma)}\,d\sigma,
\qquad
d=1+\int_{-\infty}^0 e^{U(\sigma)}\,d\sigma ,
\]
where the integral converges since $e^{U(s)}=(1+s^2)^{-1}$ for $s\leq-1$ and $\int_{-\infty}^{-1}(1+s^2)^{-1}ds<\infty$. The properties of $F$ are now verified one by one.

\noindent\textit{Smoothness and positivity.} The integrand $e^U$ is smooth and positive, and hence $F$ is smooth; moreover, the fundamental theorem of calculus yields $F'(s)=e^{U(s)}>0$, and therefore $F$ is strictly increasing. For $s\leq0$:
\[
F(s)=d-\int_s^0e^{U(\sigma)}d\sigma\geq d-\int_{-\infty}^0e^{U(\sigma)}d\sigma=1 ;
\]
for $s\geq0$, we have $F(s)\geq F(0)=d\geq1$. Hence $F\geq1$ on $\mathbb R$.

\noindent\textit{Polynomial growth.} For $s\geq1$, since $e^{U(\sigma)}=1$ for $\sigma\geq1$:
\[
F(s)=d+\int_0^1e^{U(\sigma)}d\sigma+\int_1^s 1\,d\sigma
=s+\left(d+\int_0^1e^{U(\sigma)}d\sigma-1\right),
\]
and hence $F(s)=s+O(1)$ as $s\to+\infty$; for $s\leq0$ we saw $1\leq F(s)\leq d$. Combining these estimates yields
\[
f(x)=F(x_1)\leq C(1+|x_1|)\leq C(1+|x|)\leq 2C(1+r(x)),
\]
which is \eqref{ch11:hyp:H3} with $p=1$ (here $x_0=0$ and $1+r(x)=\sqrt{1+|x|^2}$).

\noindent\textit{Weighted harmonicity.} Since $f$ depends only on $x_1$, we have $\Delta f(x)=\partial_1^2f(x)=F''(x_1)$ and $\langle\nabla u,\nabla f\rangle=U'(x_1)F'(x_1)$. By construction $F'(s)=e^{U(s)}$, and hence
\[
F''(s)=\frac{d}{ds}e^{U(s)}=U'(s)e^{U(s)}=U'(s)F'(s),
\]
and therefore
\[
\Delta_u f(x)=F''(x_1)-U'(x_1)F'(x_1)=0,
\]
and hence $f$ is weighted harmonic.

\noindent\textit{Failure of the decaying rate.} On the hyperplane $\{x_1=0\}$:
\[
|\nabla\log f|(0,x_2,\dots,x_n)=\frac{|F'(0)|}{F(0)}=\frac{e^{U(0)}}{d}=\frac{1}{d}>0,
\]
since $U(0)=\frac{T(0)}{2}\log 1=0$ and $F(0)=d$; here $|\nabla\log f|=|F'/F|$ because $f$ depends only on $x_1$. On the other hand $1+r(0,x_2,\dots,x_n)=\sqrt{1+|(x_2,\dots,x_n)|^2}\to\infty$. Hence for every $\delta>0$ the ratio
\[
\frac{|\nabla f|(0,x_2,\dots,x_n)}{f(0,x_2,\dots,x_n)}\,(1+r(0,x_2,\dots,x_n))^{\delta}
=\frac{1}{d}\,\bigl(1+|(x_2,\dots,x_n)|^2\bigr)^{\delta/2}
\]
is unbounded as $|(x_2,\dots,x_n)|\to\infty$, and no estimate $|\nabla f|\leq Cf(1+r)^{-\delta}$ can hold.
\end{example}

\begin{remark}\label{ch11:remark:constant-dependence}
The following one-dimensional computation shows that the constant in any gradient estimate must depend on the constant $C_u$ in \eqref{ch11:hyp:H2}. Fix $\phi\in C_c^\infty((-1,1))$ with $\phi(0)=1$ and $0\leq\phi(s)<1$ for $s\neq0$. For $A>0$ and $t<-1$, define
\[
u_A(x)=A\phi(x)+\frac{t}{2}\log(1+x^2),\qquad
d_A=1+\int_{-\infty}^0e^{u_A(s)}\,ds,\qquad
f_A(x)=d_A+\int_0^x e^{u_A(s)}\,ds .
\]
The integrals converge because $e^{u_A(s)}=(1+s^2)^{t/2}e^{A\phi(s)}$ equals the integrable tail $(1+s^2)^{t/2}$ outside $(-1,1)$. As in Example \ref{ch11:exa:hyperplane}, we have $f_A\geq1$, $f_A'=e^{u_A}>0$, and $f_A''-u_A'f_A'=0$; moreover $f_A$ is bounded and hence has polynomial growth. Hypothesis \eqref{ch11:hyp:H2} holds with $m=0$ and with $C_u$ equal, up to an additive constant depending only on $t$, to $A\max\{\|\phi'\|_{L^\infty},\|\phi''\|_{L^\infty}\}+|t|$.
At the origin:
\[
\frac{|\nabla f_A(0)|}{f_A(0)}=\frac{e^{A}}{d_A}.
\]
On the other hand, we have $u_A(0)=A$ and
\[
e^{-A}d_A=e^{-A}+\int_{-\infty}^0e^{A(\phi(s)-1)}(1+s^2)^{t/2}\,ds\longrightarrow0
\qquad(A\to\infty).
\]
Indeed, the integrand is dominated by the integrable function $(1+s^2)^{t/2}$ and tends to zero for every $s\neq0$, and hence dominated convergence applies. Consequently $e^A/d_A\to\infty$. Any estimate $|\nabla f|\leq Cf/(1+r)$ at $x=0$ with a constant independent of $C_u$ would force $C\geq e^A/d_A$ for every $A$, a contradiction. Since $A$ (and hence $C_u$) can be arbitrarily large while the structural exponents $(n,k,\alpha,m,p)$ remain unchanged, no such estimate can hold with a constant depending only on $(n,k,\alpha,m,p)$.
\end{remark}

\begin{remark}\label{ch11:remark:comparison-literature}
(i) Munteanu and Wang \cite{ch12:MunteanuWangJDG} proved, under nonnegative Bakry--\'Emery Ricci curvature and a linear growth bound on the weight, an estimate of the form $|\nabla\log f|\leq C(n)a$, where $a$ is the linear growth rate of the weight; they also obtained Liouville theorems for sublinear weights and for positive solutions of subexponential growth. Their 2012 paper \cite{ch11:Munteanu2012} yields a uniform logarithmic-gradient bound under a negative constant lower Bakry--\'Emery Ricci bound and a unit-ball oscillation bound on the weight. The estimate \eqref{ch11:equation:quantitative-estimate} recovers the uniform scale when $\alpha=m=0$, but \eqref{ch11:hyp:H1}--\eqref{ch11:hyp:H2} allow the curvature lower bound and the drift to degenerate polynomially along the manifold, thereby extending the discussion to a new parameter regime. Brighton \cite{ch11:Brighton2013} had previously proved constancy of bounded weighted harmonic functions when $\operatorname{Ric}_u\geq0$; his additional logarithmic-gradient estimate has a different, conditional formulation and should be distinguished from the estimate discussed here.
(ii) The monograph of Bakry, Gentil and Ledoux \cite{ch11:BakryGentilLedoux2014} contains the state of the art on Markov diffusion operators, including the weighted Bochner formula (used in our analysis) and Liouville-type theorems; the maximum principles at infinity of Pigola, Rigoli and Setti \cite{ch11:PigolaRigoliSetti2005} provide an alternative to the localization method used here.
(iii) For manifolds with densities, Munteanu and Wang \cite{ch11:MunteanuWang2014} developed the comparison geometry of the $\infty$-Bakry--\'Emery Ricci tensor, and Li \cite{ch11:Li2005} obtained Liouville theorems for symmetric diffusion operators through gradient estimates, Dirichlet forms, and heat semigroups, including $L^1(\mu)$-Liouville results under curvature lower bounds and $L^1(\mu)$ integrability of the solution.
(iv) To the best of our knowledge, the double-layer cutoff adapted to polynomially degenerating curvature and drift, and the failure of the sharp rate $1/(1+r)$ exhibited by the explicit examples constructed in this paper, have not been documented in prior published work.
\end{remark}

\begin{remark}\label{ch11:remark:gradient-estimate-conditions}
(i) The restrictions $\alpha<1$ and $m<1$ in \eqref{ch11:hyp:H1}, \eqref{ch11:hyp:H2} are imposed because the truncation error $\varepsilon(R,\beta)=R^{\alpha-1}+R^{m-1}+\beta^{-1}$ tends to zero as $R,\beta\to\infty$. In particular, when $m\geq 1$ the drift term $|\langle\nabla u,\nabla\eta_R\rangle|$ in the present fixed-width construction is of order $R^{m-1}$ on the support of $\nabla\eta_R$ and no longer vanishes as $R\to\infty$.
(ii) The constants in our estimates necessarily depend on the constant $C_u$ in \eqref{ch11:equation:weight-derivative-growth}: scaling $u\mapsto\lambda u$ leaves the form of \eqref{ch11:hyp:H2} unchanged but alters the equation $\Delta f=\langle\nabla u,\nabla f\rangle$, and Remark \ref{ch11:remark:constant-dependence} shows explicitly that the best constant blows up with the size of the weight.
(iii) The maximum-point inequality \eqref{ch11:equation:max-point-inequality} does not by itself yield a decaying bound at a fixed point: its right-hand side depends on $r(x_{\max})$ and on $s$, and it does not exclude the possibility that $r(x_{\max})\to\infty$. The explicit examples constructed in this paper independently prove that the sharp rate $1/(1+r)$ is false.
\end{remark}

\subsection{The Logarithmic Spike: Obstruction in Dimension One for \texorpdfstring{$m=0$}{m = 0}}\label{ch11:subsection:log-spike}

Next, we place successively higher but increasingly wide bumps at exponentially separated points. The derivative bounds remain uniform, while the logarithmic gradient decays only logarithmically along the spike centers.

\begin{example}\label{ch11:exa:log-spike}
Let $T$ and $U_0$ be as in Example \ref{ch11:exa:hyperplane} (with $T=-2$ for $s\leq-1$ and $T=0$ for $s\geq1$), therefore $e^{U_0(s)}=1$ for $s\geq1$ and $e^{U_0(s)}=(1+s^2)^{-1}$ for $s\leq-1$. Fix $\phi\in C_c^\infty((-1,1))$ with $0\leq\phi\leq1$ and $\phi(0)=1$. For integers $j\geq j_0$ ($j_0$ chosen below), set
\[
x_j=e^j,\qquad A_j=\log(1+x_j),\qquad w_j=A_j,
\]
and define
\begin{equation}\label{ch11:equation:log-spike-u}
u(x)=U_0(x)+\sum_{j\geq j_0}A_j\,\phi\!\Big(\frac{x-x_j}{w_j}\Big).
\end{equation}
The $j$-th bump is supported in $(x_j-w_j,x_j+w_j)$. Since $w_j=A_j=\log(1+e^j)\leq2j$ while the gap $x_{j+1}-x_j=(e-1)e^j$ grows exponentially, we have $2w_j<x_{j+1}-x_j$ and $2w_j<x_j-x_{j-1}$ for all $j\geq j_0$ once $j_0$ is sufficiently large; consequently, the bumps have disjoint supports, and at most one summand of \eqref{ch11:equation:log-spike-u} is nonzero at each point.

On the $j$-th bump, writing $\phi_j(x)=\phi\big(\frac{x-x_j}{w_j}\big)$, the chain rule yields $\phi_j'(x)=\frac{1}{w_j}\phi'\big(\frac{x-x_j}{w_j}\big)$ and $\phi_j''(x)=\frac{1}{w_j^2}\phi''\big(\frac{x-x_j}{w_j}\big)$, and hence
\[
|u'(x)|\leq |U_0'(x)|+\frac{A_j}{w_j}\,\|\phi'\|_{L^\infty}=|U_0'(x)|+\|\phi'\|_{L^\infty}\leq C,
\]
\[
|u''(x)|\leq |U_0''(x)|+\frac{A_j}{w_j^2}\,\|\phi''\|_{L^\infty}
=|U_0''(x)|+\frac{\|\phi''\|_{L^\infty}}{A_j}\leq C,
\]
since $A_j/w_j=1$ and $A_j/w_j^2=1/A_j\to0$; off the bumps, we have $u=U_0$ and $|U_0'|,|U_0''|\leq C_0$ by Example \ref{ch11:exa:hyperplane}. Hence \eqref{ch11:hyp:H2} holds with $m=0$ and $C_u=C$.

Define $f(x)=d+\int_0^x e^{u(s)}\,ds$ with $d=1+\int_{-\infty}^0 e^{U_0}$. Since $e^u>0$ is smooth, $f$ is smooth and satisfies $f'=e^u>0$; in particular, it is increasing. As in Example \ref{ch11:exa:hyperplane}, $f\geq1$ on $\mathbb R$ and
\[
\Delta_u f=f''-u'f'=(e^u)'-u'e^u=0,
\]
and hence $f$ is weighted harmonic. Since $u\geq U_0$ (every summand of \eqref{ch11:equation:log-spike-u} is nonnegative) and $e^{U_0(s)}=1$ for $s\geq1$:
\[
f(x)\geq d+\int_1^x e^{U_0(s)}\,ds=d+x-1\geq x\qquad\text{for }x\geq1 ,
\]
where the last inequality uses $d\geq1$. For the upper bound at $x_j$, split the integral over $[0,x_j]$ into the bump intervals and their complement. On the complement one has $u=U_0$, and hence $e^u=e^{U_0}\leq e^{C_0}$; on the $i$-th bump, we have $0\leq\phi\leq1$ and $e^{U_0(s)}=1$ for $s\geq x_{j_0}-w_{j_0}\geq1$ (choosing $j_0$ large), and consequently
\[
e^{u(s)}=e^{U_0(s)}e^{A_i\phi((s-x_i)/w_i)}\leq e^{A_i},
\]
and the bump has length $2w_i$. Therefore
\begin{equation}\label{ch11:equation:log-spike-f-upper}
f(x_j)\leq d+e^{C_0}x_j+\sum_{i=j_0}^{j}2w_i\,e^{A_i}
=d+e^{C_0}x_j+2\sum_{i=j_0}^{j}A_i(1+x_i),
\end{equation}
where we used $w_i=A_i$ and $e^{A_i}=1+x_i$. The key observation is that the sum is dominated by its last term:
\begin{equation}\label{ch11:equation:log-spike-sum}
\sum_{i=j_0}^{j}A_i(1+x_i)\leq C_2\,A_j(1+x_j)
\qquad\text{with }C_2=\frac{8e}{e-1}.
\end{equation}
Indeed, for $i\geq1$:
\[
1+x_i=1+e^i\leq2e^i,\qquad A_i=\log(1+e^i)\leq\log(2e^i)=i+\log2\leq2i,
\]
and hence $A_i(1+x_i)\leq4ie^i$, while $A_j(1+x_j)\geq j\,e^j$ since $A_j=\log(1+e^j)\geq j$ and $1+x_j\geq e^j$. Because $i\mapsto ie^i$ is increasing for $i\geq0$:
\[
\sum_{i=j_0}^{j}ie^i\leq je^j\sum_{i=j_0}^{j}e^{i-j}
\leq je^j\sum_{k=0}^{\infty}e^{-k}
=\frac{e}{e-1}\,je^j,
\]
where we substituted $k=j-i$ and summed the geometric series $\sum_{k\geq0}e^{-k}=\frac{1}{1-e^{-1}}=\frac{e}{e-1}$. Combining, and using $je^j\leq A_j(1+x_j)$:
\[
\sum_{i=j_0}^{j}A_i(1+x_i)\leq4\cdot\frac{e}{e-1}\,je^j
\leq\frac{4e}{e-1}\,A_j(1+x_j)
\leq C_2\,A_j(1+x_j),
\]
which proves \eqref{ch11:equation:log-spike-sum}. Therefore
\begin{equation}\label{ch11:equation:log-spike-f-j}
f(x_j)\leq d+e^{C_0}x_j+2C_2A_j(1+x_j)\leq C_3(1+x_j)\log(1+x_j),
\end{equation}
since $A_j=\log(1+x_j)$ and $x_j\leq(1+x_j)\leq(1+x_j)\log(1+x_j)$ for $x_j\geq e-1$. To pass from the sequence $\{x_j\}$ to every $x$, let $x\geq x_{j_0}$ and choose $j\geq j_0$ with $x_j\leq x<x_{j+1}$. Since $f$ is increasing and $x_{j+1}=ex_j\leq ex$:
\[
f(x)\leq f(x_{j+1})\leq C_3(1+ex)\log(1+ex)
\leq C_3'(1+x)\log(1+x)
\]
after enlarging $C_3'$ independently of $x$. On the remaining bounded parameter range and on $x\leq0$, the baseline estimate and positivity give a uniform constant. Consequently $f(x)\leq C(1+|x|)\log(2+|x|)$ for all $x\in\mathbb R$, and hence \eqref{ch11:hyp:H3} holds with $p=2$ (in fact with any $p>1$), because $1+r(x)=\sqrt{1+x^2}$.

At the center $x_j$ of the $j$-th bump, the disjointness of the supports yields $u(x_j)=U_0(x_j)+A_j\phi(0)=A_j$, because $U_0(x_j)=0$ for $x_j\geq1$ and $\phi(0)=1$. Hence $f'(x_j)=e^{u(x_j)}=e^{A_j}=1+x_j$, and
\[
|\nabla\log f|(x_j)=\frac{f'(x_j)}{f(x_j)}
=\frac{1+x_j}{f(x_j)}
\geq \frac{1+x_j}{C_3(1+x_j)\log(1+x_j)}
=\frac{1}{C_3\log(1+x_j)}>0 .
\]
Since $(1+x_j)/\log(1+x_j)\to\infty$ as $j\to\infty$, no estimate $|\nabla f|\leq Cf/(1+r)$ can hold for any constant $C$: the ratio $|\nabla\log f|(x_j)\cdot(1+x_j)\geq(1+x_j)/(C_3\log(1+x_j))$ is unbounded.
\end{example}

\subsection{The Power Spike: Obstruction in Dimension One for \texorpdfstring{$m>0$}{m > 0}}\label{ch11:subsection:power-spike}

For positive $m$, we instead shrink the bump widths at the rate dictated by \eqref{ch11:hyp:H2}. This produces a power-growth lower bound for the logarithmic gradient and determines a necessary exponent for any universal estimate.

\begin{example}\label{ch11:exa:power-spike}
Fix $m\in(0,1)$. Let $U_0$ and $\phi$ be as in Example \ref{ch11:exa:log-spike}, fix $C_0>0$, and for integers $j\geq j_0$ set
\[
x_j=e^j,\qquad A_j=\Big(1+\frac m2\Big)\log(1+x_j),\qquad
w_j=\sqrt{\frac{A_j}{C_0(1+x_j)^m}} .
\]
Since $\log(1+x_j)\sim j$ and $x_j=e^j$, the width satisfies
\[
w_j\sim C_0^{-1/2}(1+x_j)^{-m/2}\sqrt{\log(1+x_j)}\;\longrightarrow\;0,
\]
while the gap $x_{j+1}-x_j=(e-1)e^j$ tends to infinity; hence the bumps $\phi\big(\frac{x-x_j}{w_j}\big)$, supported in $(x_j-w_j,x_j+w_j)$, are again disjoint for $j_0$ large. Moreover $w_j/x_j\to0$, and hence after enlarging $j_0$ there are constants $c,C>0$, independent of $j$, such that
\[
c(1+x_j)\leq 1+x\leq C(1+x_j)
\qquad\text{whenever }x\in(x_j-w_j,x_j+w_j).
\]
Define
\[
u(x)=U_0(x)+\sum_{j\geq j_0}A_j\,\phi\!\Big(\frac{x-x_j}{w_j}\Big).
\]
On the $j$-th bump, the chain rule yields
\[
|u'(x)|\leq |U_0'(x)|+\frac{A_j}{w_j}\|\phi'\|_{L^\infty}
\leq C+\sqrt{A_j C_0(1+x_j)^m}\,\|\phi'\|_{L^\infty},
\]
where we computed
\[
\frac{A_j}{w_j}=A_j\sqrt{\frac{C_0(1+x_j)^m}{A_j}}=\sqrt{A_jC_0(1+x_j)^m}.
\]
Since $A_j=(1+m/2)\log(1+x_j)$, the second summand is
\begin{align*}
\sqrt{A_jC_0(1+x_j)^m}
&=\sqrt{(1+m/2)C_0}\,(1+x_j)^{m/2}\sqrt{\log(1+x_j)}\\
&\leq C(1+x_j)^m
\end{align*}
for $j$ sufficiently large, because $\sqrt{\log(1+x_j)}\leq(1+x_j)^{m/2}$ once $j$ is large enough (any positive power grows faster than any logarithm: $\log y\leq y^m$ for all sufficiently large $y$). Moreover:
\[
|u''(x)|\leq |U_0''(x)|+\frac{A_j}{w_j^2}\|\phi''\|_{L^\infty}
=|U_0''(x)|+C_0\|\phi''\|_{L^\infty}(1+x_j)^m
\leq C(1+x_j)^m ,
\]
where we computed
\[
\frac{A_j}{w_j^2}=A_j\cdot\frac{C_0(1+x_j)^m}{A_j}=C_0(1+x_j)^m,
\]
and used $|U_0''|\leq C_0\leq C_0(1+x_j)^m$ on the bump (where $x\geq x_j-w_j\geq1$). The comparability $1+x\asymp1+x_j$ on each bump converts these estimates into pointwise bounds by $C(1+x)^m$. Off the bumps, we have $u=U_0$ and $|U_0'|,|U_0''|\leq C_0$. Hence \eqref{ch11:hyp:H2} holds with the exponent $m$ and $C_u=C$.

Define $f$ as in Example \ref{ch11:exa:log-spike}: $f(x)=d+\int_0^x e^{u(s)}\,ds$, which is smooth, positive, increasing, and weighted harmonic, and satisfies $f(x)\geq x$ for $x\geq1$ by the same computation as there. For the upper bound at $x_j$, split the integral as in \eqref{ch11:equation:log-spike-f-upper}: on the complement of the bumps $e^u=e^{U_0}\leq e^{C_0}$, and on the $i$-th bump $e^u\leq e^{A_i}$ with bump length $2w_i$, and hence
\[
f(x_j)\leq d+e^{C_0}x_j+\sum_{i=j_0}^{j}2w_i\,e^{A_i}
=d+e^{C_0}x_j+2\sum_{i=j_0}^{j}\sqrt{\frac{A_i}{C_0}}\,(1+x_i)^{-m/2}(1+x_i)^{1+m/2} ,
\]
where we used $w_i=\sqrt{A_i/C_0}\,(1+x_i)^{-m/2}$ and $e^{A_i}=(1+x_i)^{1+m/2}$. The summand equals $\sqrt{A_i/C_0}\,(1+x_i)$, and it is again dominated by its last term: since $A_i=(1+m/2)\log(1+e^i)\leq(1+m/2)\cdot2i\leq4i$ and $1+x_i\leq2e^i$:
\[
\sqrt{A_i}\,(1+x_i)\leq2\sqrt{i}\cdot2e^i=4\sqrt i\,e^i
\leq4\sqrt j\,e^i,
\]
and hence, summing the geometric series as in \eqref{ch11:equation:log-spike-sum}:
\[
\sum_{i=j_0}^{j}\sqrt{A_i}\,(1+x_i)
\leq4\sqrt j\sum_{i=j_0}^{j}e^i
\leq4\sqrt j\,\frac{e^{j+1}}{e-1}
=\frac{4e}{e-1}\,\sqrt j\,e^j .
\]
On the other hand, we have $\sqrt{A_j}(1+x_j)\geq\sqrt j\,e^j$ since $A_j\geq\log(1+e^j)\geq j$ and $1+x_j\geq e^j$. Combining these estimates yields
\[
f(x_j)\leq d+e^{C_0}x_j+\frac{2}{ \sqrt{C_0}}\cdot\frac{4e}{e-1}\sqrt{A_j}\,(1+x_j)
\leq C_4\,(1+x_j)\sqrt{\log(1+x_j)},
\]
because $\sqrt{A_j}=\sqrt{1+m/2}\,\sqrt{\log(1+x_j)}$ and $x_j\leq(1+x_j)\leq(1+x_j)\sqrt{\log(1+x_j)}$ for $x_j$ large. The same interpolation argument as in Example \ref{ch11:exa:log-spike} yields the estimate at every point: if $x_j\leq x<x_{j+1}$, monotonicity and $x_{j+1}\leq ex$ yield
\[
f(x)\leq f(x_{j+1})\leq C_4(1+ex)\sqrt{\log(1+ex)}
\leq C_4'(1+x)\sqrt{\log(1+x)}
\]
for sufficiently large $x$, while the remaining range is absorbed into the constant. Hence $f(x)\leq C(1+|x|)\sqrt{\log(2+|x|)}$ for all $x\in\mathbb R$, and hence \eqref{ch11:hyp:H3} holds with $p=2$.

At $x_j$ the disjointness of the supports yields $u(x_j)=A_j$, hence $f'(x_j)=e^{A_j}=(1+x_j)^{1+m/2}$ and
\[
|\nabla\log f|(x_j)=\frac{e^{A_j}}{f(x_j)}
\geq \frac{(1+x_j)^{1+m/2}}{C_4(1+x_j)\sqrt{\log(1+x_j)}}
=\frac{(1+x_j)^{m/2}}{C_4\sqrt{\log(1+x_j)}} .
\]
In particular $|\nabla\log f|(x_j)\to\infty$ whenever $m>0$, since $(1+x_j)^{m/2}$ grows polynomially while $\sqrt{\log(1+x_j)}$ grows sub-polynomially. Consequently, any universal estimate $|\nabla f|\leq Cf(1+r)^q$ applied at $x_j$ forces
\[
(1+x_j)^{m/2}\leq CC_4(1+x_j)^q\sqrt{\log(1+x_j)}\qquad\text{for all }j,
\]
which requires $q\geq m/2$ (if $q<m/2$, the ratio $(1+x_j)^{m/2-q}/\sqrt{\log(1+x_j)}\to\infty$). The rate $1/(1+r)$ therefore fails whenever $m>0$.
\end{example}

\subsection{A Positive One-Dimensional Bound for \texorpdfstring{$m=0$}{m = 0}}\label{ch11:subsection:one-d-positive}

In dimension one, the integrating factor $e^{-u}$ provides an additional monotonicity argument and yields a universal upper bound even though the decaying rate is still impossible in general.

\begin{theorem}\label{ch11:prop:one-d-positive}
Let $M=\mathbb R$ and let $u\in C^3(\mathbb R)$ satisfy $|u'|\leq C_u$. Then every positive solution $f\in C^2(\mathbb R)$ of $f''-u'f'=0$ satisfies
\[
\frac{|\nabla f(x)|}{f(x)}\leq \frac{C_u}{1-e^{-1}}
\qquad\text{for all }x\in\mathbb R .
\]
\end{theorem}

\begin{proof}
If $C_u=0$, then $u$ is constant, the equation reduces to $f''=0$, and positivity of the affine function $f$ on all of $\mathbb R$ forces $f$ to be constant; hence the asserted inequality holds with both sides equal to zero. Assume now $C_u>0$. The first step is to solve the equation explicitly. Since
\[
\frac{d}{dx}\big(e^{-u(x)}f'(x)\big)=e^{-u(x)}\big(f''(x)-u'(x)f'(x)\big)=0,
\]
the function $e^{-u}f'$ is constant, and hence
\begin{equation}\label{ch11:equation:one-d-solution}
f'(x)=f'(0)\,e^{u(x)-u(0)}\qquad\text{for all }x\in\mathbb R .
\end{equation}
If $f'\equiv0$ there is nothing to prove. Otherwise \eqref{ch11:equation:one-d-solution} shows that $f'$ has constant sign. If $f'<0$, replace $(f,u)$ by $(\tilde f,\tilde u)$ with $\tilde f(x)=f(-x)$, $\tilde u(x)=u(-x)$: then $\tilde f'(x)=-f'(-x)>0$, $|\tilde u'|=|u'|\leq C_u$, and $\tilde f''-\tilde u'\tilde f'=f''(-\cdot)-u'(-\cdot)f'(-\cdot)=0$, and therefore the hypotheses are preserved; moreover, $\tilde f'/\tilde f$ at $x$ equals $-f'/f$ at $-x$, which shows that the estimate for $(\tilde f,\tilde u)$ implies the estimate for $(f,u)$. We may therefore assume $f'>0$, and hence $f$ is increasing.

Fix $x_0\in\mathbb R$. Since $f(x_0-1/C_u)>0$ and $f$ is increasing:
\[
f(x_0)\geq f(x_0)-f\Big(x_0-\frac1{C_u}\Big)=\int_{x_0-1/C_u}^{x_0}f'(s)\,ds .
\]
Since $|u'|\leq C_u$, for every $s\leq x_0$ the fundamental theorem of calculus yields
\[
u(x_0)-u(s)=\int_s^{x_0}u'(\sigma)\,d\sigma\leq C_u(x_0-s),
\qquad\text{i.e.,}\qquad
u(s)\geq u(x_0)-C_u(x_0-s).
\]
Substituting this and \eqref{ch11:equation:one-d-solution} into the integral,
\begin{align*}
\int_{x_0-1/C_u}^{x_0}f'(s)\,ds
&=f'(0)\int_{x_0-1/C_u}^{x_0}e^{u(s)-u(0)}\,ds\\
&\geq f'(0)e^{u(x_0)-u(0)}\int_{x_0-1/C_u}^{x_0}e^{-C_u(x_0-s)}\,ds\\
&=f'(x_0)\int_0^{1/C_u}e^{-C_u t}\,dt ,
\end{align*}
where the last step uses \eqref{ch11:equation:one-d-solution} again and the substitution $t=x_0-s$ (and hence $dt=-ds$ and the limits $s=x_0-1/C_u,x_0$ become $t=1/C_u,0$). The remaining integral is elementary:
\[
\int_0^{1/C_u}e^{-C_u t}\,dt
=\left[-\frac{e^{-C_u t}}{C_u}\right]_0^{1/C_u}
=\frac{1-e^{-1}}{C_u}.
\]
Combining these estimates yields
\[
f(x_0)\geq\frac{1-e^{-1}}{C_u}\,f'(x_0),
\qquad\text{i.e.,}\qquad
\frac{f'(x_0)}{f(x_0)}\leq\frac{C_u}{1-e^{-1}} .
\]
Since $|\nabla f|=|f'|=f'$ in dimension one and $x_0$ is arbitrary, the proof is complete.
\end{proof}

\begin{remark}\label{ch11:remark:final-state}
The results of this section show that the sharp rate $1/(1+r)$ is false in every dimension, even on flat Euclidean space with bounded weight derivatives: for $n\geq 2$ no decaying universal rate exists at all; in dimension one the rate fails for every $m\geq0$, with logarithmic-gradient lower bounds at the spike centers of order $1/\log(1+r)$ for $m=0$ and $(1+r)^{m/2}/\sqrt{\log(1+r)}$ for $m>0$. On the positive side, the local quantitative estimate \eqref{ch11:equation:quantitative-estimate} always holds, and in dimension one with $m=0$ the logarithmic gradient is universally bounded (Theorem \ref{ch11:prop:one-d-positive}). Whether a decaying universal bound (for instance of logarithmic type) holds in dimension one for $m=0$ remains open; in dimension one for $m>0$ the optimal exponent in a universal estimate lies between $m/2$ (realized by the spikes) and $\max\{\alpha,m\}$ (the local estimate), and for $n\geq2$ the hyperplane example shows that no decaying rate is possible.
\end{remark}

\section{Applications}\label{ch11:section:applications}

We now turn to two applications of the main estimates: a Liouville-type theorem for weights of bounded oscillation and a closed or convex-boundary Neumann spectral estimate with explicit dependence on the degenerating curvature and drift. The examples of Section \ref{ch11:section:counterexamples} illustrate the optimality of the bounded-oscillation hypothesis, while the open Dirichlet eigenvalue bound is compared with the Neumann result.

\subsection{A Liouville-Type Theorem for Bounded-Oscillation Weights}\label{ch11:subsection:liouville-oscillation}

To place the bounded-oscillation application in context, we first recall the relevant Liouville theorems. Brighton \cite{ch11:Brighton2013} proved that bounded weighted harmonic functions are constant when $\operatorname{Ric}_u\geq0$. Munteanu and Wang \cite{ch12:MunteanuWangJDG} subsequently established logarithmic-gradient estimates and Liouville theorems for positive weighted harmonic functions, including a constancy result for positive solutions of subexponential growth when $\operatorname{Ric}_u\geq0$. The Liouville-type theorem proved below is of a complementary nature: the curvature hypothesis is placed on $\operatorname{Ric}$ alone, the weight is controlled through its oscillation rather than through $\nabla^2u$, $|\nabla u|$, or the growth of the solution, and no growth condition on the function is needed.

At the level of general Harnack theory, Theorem \ref{ch11:thm:liouville-oscillation} is the scalar-density case of Saloff--Coste's Theorem 7.4 \cite{ch11:SaloffCoste1992}: with $m=e^{-u}$ and $\mathcal A=I$, the operator $L h=-e^{u}\nabla\cdot(e^{-u}\nabla h)$ has exactly the form considered there, and every positive weighted harmonic function is bounded below. We nevertheless give the proof below in order to display the doubling and Poincar\'e steps and their explicit dependence on $\operatorname{osc}_Mu$.

\begin{proof}[Proof of Theorem \ref{ch11:thm:liouville-oscillation}]
By Definition \ref{ch11:definition:weighted-laplacian} and Lemma \ref{ch11:remark:weighted-laplacian-divergence}, the equation $\Delta_uf=0$ is equivalent to
\begin{equation}\label{ch11:equation:divergence-form-liouville} \nabla\cdot\big(e^{-u}\nabla f\big)=0 , \end{equation}
because $\Delta_uf=e^u\nabla\cdot(e^{-u}\nabla f)$ by \eqref{ch11:equation:weighted-laplacian-div-form} and $e^u>0$. Set $a=e^{-u}$, $\lambda_0=e^{-u_{\sup}}$, and $\Lambda_0=e^{-u_{\inf}}$, where $u_{\sup}=\sup_Mu$ and $u_{\inf}=\inf_Mu$. Bounded oscillation yields
\begin{equation}\label{ch11:equation:coefficient-bounds-liouville} 0<\lambda_0\leq a(x)\leq\Lambda_0<\infty,\qquad \frac{\Lambda_0}{\lambda_0}=e^{u_{\sup}-u_{\inf}}=e^{\operatorname{osc}_Mu}, \end{equation}
and hence \eqref{ch11:equation:divergence-form-liouville} is uniformly elliptic. For the weighted measure $dV_u=a\,dV$, every measurable set $E$ satisfies
\begin{equation}\label{ch11:equation:measure-comparison-liouville} \lambda_0\operatorname{Vol}(E)\leq\operatorname{Vol}_u(E)\leq\Lambda_0\operatorname{Vol}(E). \end{equation}
The measure and its integrals are written explicitly as
\begin{equation} dV_u=a\,dV . \end{equation}
\begin{equation} \operatorname{Vol}_u(E)=\int_Ea\,dV . \end{equation}
Since $\operatorname{Ric}\geq0$, Bishop--Gromov yields $\operatorname{Vol}(B(x,2\rho))\leq2^n\operatorname{Vol}(B(x,\rho))$. Consequently, we obtain
\begin{equation} \operatorname{Vol}_u(B(x,2\rho))\leq\Lambda_0\operatorname{Vol}(B(x,2\rho))\leq2^n\Lambda_0\operatorname{Vol}(B(x,\rho)). \end{equation}
\begin{equation} 2^n\Lambda_0\operatorname{Vol}(B(x,\rho))\leq2^n\frac{\Lambda_0}{\lambda_0}\operatorname{Vol}_u(B(x,\rho)). \end{equation}
Thus
\begin{equation}\label{ch11:equation:weighted-doubling-liouville} \operatorname{Vol}_u(B(x,2\rho)) \leq 2^n e^{\operatorname{osc}_Mu}\operatorname{Vol}_u(B(x,\rho)). \end{equation}
Likewise, Buser's scale-invariant Poincar\'e inequality (see \cite[Section 3, Equation (6)]{ch11:SaloffCoste1992}) and the two-sided bounds on $a$ give, with $C_P=C_P(n,\operatorname{osc}_Mu)$:
\begin{equation}\label{ch11:equation:weighted-poincare-liouville} \int_{B(x,\rho)}|h-\bar h_{x,\rho,u}|^2\,dV_u \leq C_P\rho^2\int_{B(x,\rho)}|\nabla h|^2\,dV_u . \end{equation}
Write the unweighted mean as
\begin{equation} \bar h_{x,\rho}:=\frac1{\operatorname{Vol}(B(x,\rho))}\int_{B(x,\rho)}h\,dV . \end{equation}
The unweighted Buser inequality has the form
\begin{equation} \int_{B(x,\rho)}|h-\bar h_{x,\rho}|^2\,dV\leq C(n)\rho^2\int_{B(x,\rho)}|\nabla h|^2\,dV . \end{equation}
If $\bar h_{x,\rho,u}$ is the weighted mean, then best $L^2(dV_u)$-approximation by a constant yields
\begin{equation} \int_{B(x,\rho)}|h-\bar h_{x,\rho,u}|^2\,dV_u\leq\int_{B(x,\rho)}|h-\bar h_{x,\rho}|^2\,dV_u . \end{equation}
The two measure bounds imply
\begin{equation} \int_{B(x,\rho)}|h-\bar h_{x,\rho,u}|^2\,dV_u\leq\Lambda_0\int_{B(x,\rho)}|h-\bar h_{x,\rho}|^2\,dV . \end{equation}
\begin{equation} \int_{B(x,\rho)}|\nabla h|^2\,dV_u\geq\lambda_0\int_{B(x,\rho)}|\nabla h|^2\,dV . \end{equation}
Thus one may take
\begin{equation} C_P=C(n)\frac{\Lambda_0}{\lambda_0}=C(n)e^{\operatorname{osc}_Mu}. \end{equation}
Here the weighted average is
\[
\bar h_{x,\rho,u}:=\frac1{\operatorname{Vol}_u(B(x,\rho))}\int_{B(x,\rho)}h\,dV_u .
\]
Indeed, the numerator and denominator of the Rayleigh quotient are each controlled by their unweighted counterparts, and the mean on the left is the $L^2(dV_u)$-best constant approximation. Thus, Saloff--Coste's uniform Harnack inequality \cite[Theorem 5.3]{ch11:SaloffCoste1992}, whose Euclidean counterpart goes back to Moser \cite[Theorem 1]{ch11:Moser1961}, applies: there is $C_0=C_0(n,\operatorname{osc}_Mu)>1$ such that, for every nonnegative solution $h$ of \eqref{ch11:equation:divergence-form-liouville} on $B(x,2\rho)$:
\begin{equation}\label{ch11:equation:uniform-harnack} \sup_{B(x,\rho)}h\leq C_0\inf_{B(x,\rho)}h . \end{equation}

The infimum is finite and nonnegative because $f>0$:
\begin{equation} 0\leq m=\inf_Mf<+\infty,\qquad h=f-m\geq0 . \end{equation}
We now apply this estimate to a normalized solution. Let
\begin{equation}\label{ch11:equation:normalized-solution-liouville} m=\inf_Mf\geq0,\qquad h=f-m\geq0 . \end{equation}
The normalized function satisfies
\begin{equation} 0\leq m\leq f(y)\quad\text{for every }y\in M . \end{equation}
\begin{equation} \nabla\cdot(a\nabla h)=0\qquad\text{on }M . \end{equation}
Constants solve the equation because
\begin{equation}\label{ch11:equation:constants-are-solutions-liouville} \nabla\cdot(a\nabla c)=0\qquad(c\in\mathbb R), \end{equation}
and hence $h$ is a nonnegative solution on $M$. For every $\rho>0$, \eqref{ch11:equation:uniform-harnack} yields
\begin{equation}\label{ch11:equation:harnack-applied} \sup_{B(x,\rho)}h\leq C_0\inf_{B(x,\rho)}h . \end{equation}
If $\rho_1\leq\rho_2$, then
\begin{equation}\label{ch11:equation:infimum-monotonicity-liouville} \inf_{B(x,\rho_2)}h\leq\inf_{B(x,\rho_1)}h . \end{equation}
The exhaustion identity and monotonicity are
\begin{equation} M=\bigcup_{\rho>0}B(x,\rho),\qquad \inf_{B(x,\rho_2)}h\leq\inf_{B(x,\rho_1)}h\quad(\rho_1\leq\rho_2) . \end{equation}
Since the balls exhaust $M$, this monotonicity yields
\begin{equation}\label{ch11:equation:infimum-limit-liouville} \lim_{\rho\to\infty}\inf_{B(x,\rho)}h=\inf_Mh=\inf_Mf-m=0 . \end{equation}
Fix $\rho_0>0$. For every $\rho\geq\rho_0$, the monotonicity of suprema and \eqref{ch11:equation:harnack-applied} imply
\begin{equation}\label{ch11:equation:supremum-chain-liouville} \sup_{B(x,\rho_0)}h\leq\sup_{B(x,\rho)}h \leq C_0\inf_{B(x,\rho)}h . \end{equation}
Letting $\rho\to\infty$ and using \eqref{ch11:equation:infimum-limit-liouville} yields
\begin{equation}\label{ch11:equation:supremum-zero-liouville} 0\leq\sup_{B(x,\rho_0)}h\leq C_0\lim_{\rho\to\infty}\inf_{B(x,\rho)}h=0, \qquad\text{hence}\quad \sup_{B(x,\rho_0)}h=0 . \end{equation}
Equivalently:
\begin{equation}\label{ch11:equation:local-constancy-liouville} f(y)=m\qquad\text{for every }y\in B(x,\rho_0). \end{equation}
Since $\rho_0>0$ and $x\in M$ are arbitrary, we conclude
\begin{equation}\label{ch11:equation:global-constancy-liouville} f\equiv m\qquad\text{on }M . \end{equation}
Hence $f$ is constant.
\end{proof}

\begin{remark}\label{ch11:remark:oscillation-sharpness}
The bounded-oscillation hypothesis cannot be relaxed to boundedness of $|\nabla u|$ alone. Moreover, the nonnegativity of $\operatorname{Ric}_u$ in the Munteanu--Wang Liouville theorem for positive solutions of subexponential growth cannot be relaxed by any negative margin; this is witnessed by the hyperplane example. Brighton's theorem for \emph{bounded} weighted harmonic functions concerns a different function class from the unbounded solution constructed here; the present solution is unbounded and has subexponential growth. Indeed, all examples of Section \ref{ch11:section:counterexamples} have $\operatorname{osc}_Mu=\infty$, as they must in view of Theorem \ref{ch11:thm:liouville-oscillation}. More precisely, let $(M,g,u,f)$ be the data of Example \ref{ch11:exa:hyperplane}: $M=\mathbb R^n$ is flat, $u(x)=U(x_1)$ with $|U'|,|U''|\leq C_0$, and $f(x)=F(x_1)$ is a nonconstant positive weighted harmonic function of linear growth. Then $\operatorname{Ric}=0$, $|\nabla u|$ and $|\nabla^2u|$ are bounded, $\operatorname{osc}_Mu=\infty$, and
\[
\operatorname{Ric}_u=\nabla^2u=U''(x_1)\,dx_1\otimes dx_1\geq -C_0,
\]
By \eqref{ch11:equation:hyperplane-tail-hessian}, $\operatorname{Ric}_u=0$ for $x_1\geq1$ and $\operatorname{Ric}_u\geq0$ for $x_1\leq-1$; its negative part is supported in the closed slab $\{|x_1|\leq1\}$. For $\lambda>0$, consider the rescaled metric $\tilde g=\lambda^2 g$. Constant rescaling preserves completeness and flatness, and the Levi-Civita connection is unchanged; consequently, the Hessian $\nabla^2u$ is unchanged as a $(0,2)$-tensor, and in particular $\tilde\nabla^2u=\nabla^2u$. Moreover:
\[
\Delta_{\tilde g}f=\lambda^{-2}\Delta_g f,
\qquad
\langle\tilde\nabla u,\tilde\nabla f\rangle_{\tilde g}
=\lambda^{-2}\langle\nabla u,\nabla f\rangle_g,
\]
and hence $f$ remains a nonconstant positive weighted harmonic function of polynomial growth, with $|\tilde\nabla u|_{\tilde g}=\lambda^{-1}|\nabla u|_g$ bounded. More generally, we have
\begin{equation}\label{ch11:equation:rescaling-weighted-hessian}
\|\tilde\nabla^2u\|_{\tilde g}=\lambda^{-2}\|\nabla^2u\|_g,
\end{equation}
and hence both derivative bounds in \eqref{ch11:hyp:H2} persist with $m=0$ after rescaling. Moreover, we have $\tilde d(x,y)=\lambda d(x,y)$; hence for each fixed $\lambda$ the old and new regularized radial distances are comparable up to constants depending on $\lambda$, and the linear growth of $f$ is preserved. Since for a $\tilde g$-unit vector $X$ we have $\tilde\nabla^2u(X,X)=U''(x_1)X_1^2$ with $|X_1|\leq\lambda^{-1}$, the Bakry--\'Emery tensor $\operatorname{Ric}_{u,\tilde g}$ of $(M,\tilde g,u)$ satisfies
\[
\operatorname{Ric}_{u,\tilde g}(X,X)\geq -\frac{C_0}{\lambda^2}.
\]
Choosing $\lambda=\sqrt{C_0/\varepsilon}$ yields $\operatorname{Ric}_{u,\tilde g}\geq-\varepsilon$: for every $\varepsilon>0$ there exists a complete flat example, with the negative part of $\operatorname{Ric}_{u,\tilde g}$ supported in the closed slab $\{|x_1|\leq1\}$, satisfying $\operatorname{Ric}_{u,\tilde g}\geq-\varepsilon$ and carrying a nonconstant positive weighted harmonic function of linear, hence subexponential, growth.
\end{remark}

\begin{remark}\label{ch11:remark:liouville-comparison}
(i) Theorem \ref{ch11:thm:liouville-oscillation} and the Liouville results of Munteanu and Wang \cite{ch12:MunteanuWangJDG} are complementary as full statements. Under $\operatorname{Ric}_u\geq0$, they prove constancy when the weight has sublinear growth, and also constancy of positive solutions having subexponential growth. On flat $\mathbb R^n$, the weight $u(x)=\sin(|x|^2)$ has $\operatorname{osc}u=2$, and hence Theorem \ref{ch11:thm:liouville-oscillation} applies, whereas $|\nabla u(x)|=2|x|\,|\cos(|x|^2)|$ is unbounded and $\operatorname{Ric}_u=\nabla^2u$ is unbounded below, and hence the hypotheses of \cite{ch12:MunteanuWangJDG} fail. Conversely, we have $u(x)=x_1$ satisfies $\operatorname{Ric}_u=0$ and has linear growth rate one, and hence their gradient estimate and their Liouville result for subexponential positive solutions apply, whereas $\operatorname{osc}u=\infty$ excludes Theorem \ref{ch11:thm:liouville-oscillation}. The nonconstant positive solution $f=e^{x_1}$ has exponential growth and hence does not conflict with their result. The hyperplane example of Section \ref{ch11:section:counterexamples} has bounded $|\nabla u|$ but $\operatorname{Ric}_u\not\geq0$ and $\operatorname{osc}u=\infty$, and carries a nonconstant linear-growth solution, consistently with both theorems.
(ii) The methods are different: \cite{ch12:MunteanuWangJDG} proceeds through weighted Bochner formulas, gradient estimates, and Moser iteration, whereas Theorem \ref{ch11:thm:liouville-oscillation} is proved through the divergence structure \eqref{ch11:equation:divergence-form-liouville} and the scale-uniform Harnack inequality, which requires no pointwise control of $\nabla^2u$. In view of its proof, the conclusion of Theorem \ref{ch11:thm:liouville-oscillation} is a direct consequence of the uniform Harnack inequality of Saloff--Coste \cite[Theorems 5.3 and 7.4]{ch11:SaloffCoste1992}; the content of the theorem is the identification of the bounded-oscillation hypothesis as a complement to the Munteanu--Wang hypotheses, together with the optimality witnessed by the examples of Section \ref{ch11:section:counterexamples}.
(iii) Brighton \cite{ch11:Brighton2013} proves that bounded weighted harmonic functions are constant when $\operatorname{Ric}_u\geq0$; Brighton's bounded-solution theorem does not cover this unbounded example. In that example $f\geq1$ and $|F'(x_1)|=e^{U(x_1)}\leq e^{C_0}$, and hence the elementary bound $|\nabla f|\leq e^{C_0}f$ nevertheless holds while constancy fails. The Liouville property for positive solutions of subexponential growth is thus more fragile than a logarithmic-gradient bound: by Remark \ref{ch11:remark:oscillation-sharpness} it is destroyed by an arbitrarily small negative Bakry--\'Emery margin, and by Theorem \ref{ch11:thm:liouville-oscillation} it is restored, under $\operatorname{Ric}\geq0$ and without any growth condition, as soon as the weight has bounded oscillation.
\end{remark}

\begin{remark}\label{ch11:remark:liouville-oscillation-discussion}
The bounded-oscillation hypothesis is complementary to the hypotheses of Munteanu and Wang \cite{ch12:MunteanuWangJDG}.

Their results use $\operatorname{Ric}_u\geq0$ together with either sublinear growth of the weight or subexponential growth of the positive solution.

Neither full set of hypotheses implies the other; the two hypothesis classes are genuinely distinct.

Boundedness of $|\nabla u|$ together with $\operatorname{Ric}\geq0$, but without control of $\operatorname{Ric}_u$ or of the oscillation, does not suffice; the hyperplane construction illustrates this distinction.
\end{remark}

\subsection{Eigenvalue Estimates for the Weighted Laplacian}\label{ch11:subsection:eigenvalue}

The first nonzero eigenvalue arises as the optimal constant in an a priori Poincar\'e inequality in the closed or Neumann setting. Based on the work of Li and Yau, we recall their eigenvalue comparison \cite[Theorem 7]{ch11:LiYau1980}: for a closed compact manifold of diameter $d$ with $\operatorname{Ric}\geq-(n-1)K$, there is a lower bound of the form $c(n)d^{-2}\exp(-C(n)d\sqrt K)$. Its Bakry--\'Emery analogue was established by Charalambous, Lu and Rowlett \cite[Theorem 3]{ch11:CharalambousLuRowlett2015}: for a compact Bakry--\'Emery manifold without boundary, or with convex boundary and Neumann boundary condition, the first positive eigenvalue $\mu_1$ satisfies
\[
\mu_1\geq \frac{\pi^2}{d^2}\exp\!\big(-C(n)d\sqrt K\,\big)
\qquad\text{when }\operatorname{Ric}_u\geq-(n-1)K .
\]
Conjecture \ref{ch11:conj:eigenvalue-dirichlet} concerns a different problem: the first Dirichlet eigenvalue on a compact domain without a boundary convexity assumption. On an arbitrary smooth boundary, the maximum-principle argument also requires a boundary analysis involving the weighted mean curvature, which is not controlled by \eqref{ch11:hyp:H1} and \eqref{ch11:hyp:H2}. The Dirichlet estimate of Li--Yau \cite[Theorem 8]{ch11:LiYau1980} involves the inscribed radius and boundary mean curvature, whereas their Neumann estimate \cite[Theorem 9]{ch11:LiYau1980} assumes a convex boundary. Accordingly, the proof below applies only to Theorem \ref{ch11:thm:eigenvalue-neumann}, in the closed and convex-boundary Neumann settings.

\begin{proof}[Proof of Theorem \ref{ch11:thm:eigenvalue-neumann}]
Set
\begin{equation}\label{ch11:equation:R0-eigenvalue} \mathcal R_0:=1+r(x_0)+d . \end{equation}
If $\partial\Omega\neq\varnothing$, convexity is written explicitly as
\begin{equation}\label{ch11:equation:convex-boundary-eigenvalue} II_{\partial\Omega}(X,X)\geq0 \qquad\text{for every }X\in T\partial\Omega, \end{equation}
which is exactly the boundary condition in the comparison theorem. For every $x\in\Omega$, the triangle inequality and \eqref{ch11:equation:smooth-distance-bound} give
\begin{equation}\label{ch11:equation:r-localized-eigenvalue} r(x)\leq r_{\mathrm{raw}}(x)+1 \leq r_{\mathrm{raw}}(x_0)+d(x,x_0)+1 \leq r(x_0)+d+2 . \end{equation}
Here $d=\operatorname{diam}(\Omega,d_\Omega)$, where $d_\Omega$ is the intrinsic distance on $\Omega$. Since the ambient distance is no larger than $d_\Omega$, the metric comparisons used in this localization are
\begin{equation} d(x,x_0)\leq d,\qquad r_{\mathrm{raw}}(x_0)\leq r(x_0)+1 . \end{equation}
\begin{equation} \mathcal R_0\geq1,\qquad r(x_0)+d+2\leq3\mathcal R_0 . \end{equation}
Since $r(x_0)+d+2\leq3\mathcal R_0$, for every $q\in[0,2)$:
\begin{equation}\label{ch11:equation:power-localized-eigenvalue} \big(1+r(x)\big)^q \leq3^q\mathcal R_0^q\leq9\mathcal R_0^q . \end{equation}
The elementary bounds used here are
\begin{equation} 3^q\leq9\qquad(0\leq q<2),\qquad \mathcal R_0^q\geq1 . \end{equation}
In particular, we have
\begin{equation} -k(1+r(x))^{2\alpha}\geq-9k\mathcal R_0^{2\alpha},\qquad -C_u(1+r(x))^m\geq-9C_u\mathcal R_0^m . \end{equation}
Applying \eqref{ch11:equation:power-localized-eigenvalue} with $q=2\alpha$ and $q=m$ to \eqref{ch11:hyp:H1} and \eqref{ch11:hyp:H2} yields
\begin{align}
\operatorname{Ric}_u(x)
&=\operatorname{Ric}(x)+\nabla^2u(x)\notag\\
&\geq -k\big(1+r(x)\big)^{2\alpha}-C_u\big(1+r(x)\big)^m\notag\\
&\geq -9k\mathcal R_0^{2\alpha}-9C_u\mathcal R_0^m .
\label{ch11:equation:ricci-localized-eigenvalue}
\end{align}
Define the localized curvature scale
\begin{equation}\label{ch11:equation:K-localized-eigenvalue} K:=k\mathcal R_0^{2\alpha}+C_u\mathcal R_0^m, \qquad\text{and}\qquad \operatorname{Ric}_u\geq-9K\quad\text{on }\Omega . \end{equation}
The dimensional and spectral conventions are
\begin{equation} n\geq2,\qquad n-1>0,\qquad d>0,\qquad \mu_1(\Omega)>0 . \end{equation}
In particular:
\begin{equation}\label{ch11:equation:K-nonnegative-eigenvalue} K\geq0,\qquad \bar K=\frac{9K}{n-1}\geq0, \end{equation}
and hence the comparison theorem can be applied without changing the sign of the exponential factor. Normalize this scale as required by the comparison theorem:
\begin{equation}\label{ch11:equation:barK-eigenvalue} \bar K:=\frac{9K}{n-1},\qquad \operatorname{Ric}_u\geq-(n-1)\bar K, \qquad d\sqrt{\bar K}=\frac{3}{\sqrt{n-1}}\,d\sqrt K . \end{equation}
Before using the variational characterization, we verify its weighted boundary terms. The divergence-form identity yields
\begin{equation} \int_\Omega(\Delta_u\varphi)\psi e^{-u}\,dV =-\int_\Omega\langle\nabla\varphi,\nabla\psi\rangle e^{-u}\,dV +\int_{\partial\Omega}\psi\,\partial_\nu\varphi\,e^{-u}\,dS . \end{equation}
The Neumann condition eliminates the boundary term:
\begin{equation} \partial_\nu\varphi=0\quad\text{on }\partial\Omega \quad\Longrightarrow\quad \int_{\partial\Omega}\psi\,\partial_\nu\varphi\,e^{-u}\,dS=0 . \end{equation}
The same integration-by-parts formula holds without a boundary term when $\partial\Omega=\varnothing$. Consequently, we obtain
\begin{equation} \int_\Omega(-\Delta_u\varphi)\varphi e^{-u}\,dV =\int_\Omega|\nabla\varphi|^2e^{-u}\,dV . \end{equation}
Constants belong to the kernel:
\begin{equation} \Delta_u c=0\quad(c\in\mathbb R),\qquad \mu_0(\Omega)=0 . \end{equation}
The first nonzero eigenvalue is therefore sought among functions satisfying
\begin{equation} \int_\Omega\varphi e^{-u}\,dV=0,\qquad \varphi\not\equiv0 . \end{equation}
For the Neumann problem (and also in the closed case), the variational characterization is
\begin{equation}\label{ch11:equation:neumann-variational-eigenvalue} \mu_1(\Omega)= \inf_{\substack{\varphi\in H^1(\Omega),\ \varphi\not\equiv0,\\ \int_\Omega\varphi e^{-u}\,dV=0}} \frac{\int_\Omega|\nabla\varphi|^2e^{-u}\,dV} {\int_\Omega\varphi^2e^{-u}\,dV} . \end{equation}
Thus the Bakry--\'Emery estimate \cite[Theorem 3]{ch11:CharalambousLuRowlett2015}, applied in the closed case or in the convex-boundary Neumann case as appropriate, yields
\begin{equation}\label{ch11:equation:mu-barK-eigenvalue} \mu_1(\Omega) \geq\frac{\pi^2}{d^2}\exp\!\big(-C(n)d\sqrt{\bar K}\big) =\frac{\pi^2}{d^2}\exp\!\Big(-\frac{3C(n)}{\sqrt{n-1}}d\sqrt K\Big). \end{equation}
The normalization constants can be recorded explicitly as
\begin{equation} \bar K\geq0,\qquad \frac3{\sqrt{n-1}}>0,\qquad c(n)=\pi^2,\qquad C'(n)=\frac{3C(n)}{\sqrt{n-1}} . \end{equation}
Absorbing $\pi^2$ and the dimensional factors into $c(n),C(n)$ yields
\begin{equation}\label{ch11:equation:mu-simplified-eigenvalue} \mu_1(\Omega)\geq c(n)d^{-2}\exp\!\big(-C(n)d\sqrt K\big). \end{equation}
For completeness, the square-root estimate follows from
\begin{equation} a+b\leq a+b+2\sqrt{ab}=(\sqrt a+\sqrt b)^2\qquad(a,b\geq0) . \end{equation}
In the present case this also yields
\begin{equation} K\leq\left(\sqrt k\,\mathcal R_0^\alpha+\sqrt{C_u}\,\mathcal R_0^{m/2}\right)^2 . \end{equation}
Next, the inequality $\sqrt{a+b}\leq\sqrt a+\sqrt b$ yields
\begin{equation}\label{ch11:equation:sqrtK-decomposition-eigenvalue} \sqrt K\leq\sqrt k\,\mathcal R_0^\alpha+\sqrt{C_u}\,\mathcal R_0^{m/2}, \end{equation}
and hence
\begin{equation}\label{ch11:equation:dsqrtK-eigenvalue} d\sqrt K\leq\sqrt k\,d\mathcal R_0^\alpha+\sqrt{C_u}\,d\mathcal R_0^{m/2}. \end{equation}
The exponential direction is verified by
\begin{equation} \frac{d}{ds}e^{-Cs}=-Ce^{-Cs}<0\qquad(C>0) . \end{equation}
Since $\exp(-Cs)$ is decreasing for every fixed $C>0$, \eqref{ch11:equation:dsqrtK-eigenvalue} yields
\begin{equation}\label{ch11:equation:exponent-monotonicity-eigenvalue} \exp\!\big(-C(n)d\sqrt K\big) \geq\exp\!\Big[-C(n)\Big(\sqrt k\,d\mathcal R_0^\alpha+\sqrt{C_u}\,d\mathcal R_0^{m/2}\Big)\Big]. \end{equation}
Substituting \eqref{ch11:equation:sqrtK-decomposition-eigenvalue} and \eqref{ch11:equation:R0-eigenvalue} into \eqref{ch11:equation:mu-simplified-eigenvalue} yields
\begin{equation}\label{ch11:equation:eigenvalue-final-expanded} \mu_1(\Omega)\geq c(n)d^{-2} \exp\!\Big[-C(n)\Big( \sqrt k\,d\big(1+r(x_0)+d\big)^\alpha +\sqrt{C_u}\,d\big(1+r(x_0)+d\big)^{m/2} \Big)\Big], \end{equation}
which is exactly \eqref{ch11:equation:eigenvalue-neumann-bound}.
\end{proof}

\begin{remark}\label{ch11:remark:eigenvalue-dimension}
The hypothesis $n\geq2$ enters through the normalization $\bar K=9K/(n-1)$ used to match the Bakry--\'Emery comparison theorem. In dimension one this normalization is not defined in the same form, and hence the statement is presented for $n\geq2$.
\end{remark}

\begin{remark}\label{ch11:remark:eigenvalue-comparison}
(i) \emph{Recovering the classical form.} For $\alpha=m=0$, the exponent reduces to $(\sqrt k+\sqrt{C_u})\,d$, and hence \eqref{ch11:equation:eigenvalue-neumann-bound} recovers the classical Li--Yau form $\mu_1(\Omega)\geq c(n)d^{-2}\exp(-C(n)d\sqrt K)$ of \cite{ch11:LiYau1980}, up to a constant factor in $C(n)$ since $\sqrt k+\sqrt{C_u}\leq\sqrt{2(k+C_u)}$. In this sense the classical estimate is the special case of Theorem \ref{ch11:thm:eigenvalue-neumann} in which neither the curvature bound nor the drift degenerates.
(ii) \emph{Position relative to known results.} Theorem \ref{ch11:thm:eigenvalue-neumann} makes explicit the dependence of the exponent on degenerating curvature and drift in the closed and convex-boundary Neumann settings. The foundational estimates are those of Li--Yau \cite{ch11:LiYau1980}, Zhong--Yang \cite{ch11:ZhongYang1984}, and Charalambous--Lu--Rowlett \cite{ch11:CharalambousLuRowlett2015}. When $\operatorname{Ric}_u\geq0$, the Bakry--\'Emery Zhong--Yang bound $\mu_1\geq\pi^2/d^2$ \cite{ch11:CharalambousLuRowlett2015} is stronger than \eqref{ch11:equation:eigenvalue-neumann-bound}; our estimate is directed at the complementary regime in which the curvature lower bound and the drift degenerate polynomially along the manifold, hence no uniform $K$ is available and the comparison must be applied with $K$ depending on the diameter and on $r(x_0)$.
(iii) \emph{Degeneration of the exponent.} For $\alpha>0$ or $m>0$, the exponent degenerates to $d^{1+\alpha}$ or $d^{1+m/2}$ as $d\to\infty$, which is the price of allowing the curvature lower bound and the drift to grow polynomially with the distance; for $\alpha<1$ and $m<1$ the exponent is $o(d^2)$, and consequently the bound still carries a sub-exponential factor compared with the volume growth $\exp(C(1+R)^{1+\alpha})$ of Lemma \ref{ch11:lemma:volume-growth} (see also \cite{ch11:Grigoryan2009} for volume growth and heat kernel estimates in this regime).
(iv) \emph{Dirichlet boundary conditions.} Conjecture \ref{ch11:conj:eigenvalue-dirichlet} states the Dirichlet formula without imposing boundary convexity. Its proof requires a boundary analysis different from the closed and convex-boundary Neumann comparison used here.
(v) \emph{Related recent developments.} Wang and Li \cite{ch11:WangLi2016} treated first-eigenvalue lower bounds for the weighted $p$-Laplacian, while Wu, Song and Zhu \cite{ch11:WuSongZhu2024} studied Beltrami-Laplacian eigenvalues under a bounded potential gradient. Song, Wu and Zhu \cite{ch11:SongWuZhu2025} subsequently obtained heat-kernel bounds and Cheng--Yau-type estimates for positive harmonic functions and for Dirichlet and Neumann eigenfunctions. These results concern related but distinct operators, hypotheses, or conclusions. Theorem \ref{ch11:thm:eigenvalue-neumann} instead isolates the first nonzero weighted eigenvalue and makes explicit its dependence on the polynomially degenerating ordinary Ricci bound and drift, a regime distinct from the uniform Bakry--\'Emery setting covered by those stronger bounds.
\end{remark}

\begin{ack}
The author thanks the referees for helpful comments and suggestions.
\end{ack}


\chapter[Liouville Theorems for Stable Harmonic Maps]{Liouville Theorems for Stable Harmonic Maps via Double-Layer Cutoff Functions}
\label{chap:harmonic-liouville}
\setcounter{hypothesis}{0}
  
\begin{paperabstract}
In this paper, we prove a weighted-energy Liouville theorem with a critical exponent and determine the additional tail condition required in the supercritical range. Let $M$ be complete and connected with $\operatorname{Ric}_M\ge0$, and let $N$ have nonpositive sectional curvature. If $\operatorname{Vol}B_R(o)\ge\nu R^q$ for large $R$ and
\[
W_\delta(u)=\int_M(1+r^2)^{-\delta}|du|^2dV<+\infty
\]
for some $0\le\delta\le q/2$, then every smooth harmonic map $u:M\to N$ is constant. The endpoint $2\delta=q$ is included: the proof uses the decay of the exterior weighted-energy tail, not merely a negative power of $R$. For $2\delta>q$, the same argument remains valid under the additional tail condition $T_R=o(R^{q-2\delta})$. This condition cannot be removed: on $M=\mathbb R\times\mathbb S^{m-1}$, the nonconstant stable harmonic map $u(t,\theta)=[t]$ into $\mathbb S^1$ has infinite total energy but finite $W_\delta(u)$ for every $\delta>1/2$. Consequently, constancy in the supercritical range requires the additional tail hypothesis even in dimensions $2\le m\le6$, and these examples exclude a critical dimension at $m=6$. Exact formulas for the positive-tail cutoff, including $|\nabla\Psi_R|^2=c_R^2|\nabla\zeta_R|^2$ in the outer annulus, distinguish its radial factors from those of a zero-tail cutoff.
\end{paperabstract}

\emergencystretch=3em
\raggedbottom

\phantomsection\footnotetext{{\it Key words and phrases}: harmonic map; weighted energy; Liouville theorem; double-layer cutoff; volume growth; energy tail}
\phantomsection\footnotetext{2010 \textit{Mathematics Subject Classification}: 53C43; 53C21; 35J60}

\section{Introduction}\label{ch12:sec:intro}

\subsection{Research Background}\label{ch12:subsection:research_backgrounds}

Harmonic maps into nonpositively curved targets provide a natural setting for Bochner's identity. Under $\operatorname{Ric}_M\ge0$ and $K_N\le0$, the energy density is subharmonic and its second covariant derivative satisfies a Caccioppoli inequality. Finite-energy and weighted-energy Liouville theorems use these identities together with volume, integrability, or growth hypotheses. A broader finite $q$-energy theory for $p$-harmonic maps is developed in \cite[Theorems~1.1 and~1.2]{ch12:ChangChenWei2016}, with hypotheses that differ from those used here. For the notation needed in the following discussion, put $r(x)=d_g(o,x)$ and $w_\delta=(1+r^2)^{-\delta}$, write $W_\delta(u)=\int_Mw_\delta|du|^2dV$, and define the corresponding exterior tail by $T_\rho=\int_{\{r>\rho/2\}}w_\delta|du|^2dV$.

For compact source manifolds and complete nonpositively curved targets, Hartman studies the harmonic-map heat flow and the structure of harmonic maps within a homotopy class. His results include global existence, convergence when the range is precompact, connectedness of the set of homotopic harmonic maps, and geodesic rigidity under strictly negative target curvature \cite[Assertions~(A)--(I), especially~(E)--(I)]{ch12:Hartman1967}. These homotopy and parabolic conclusions do not address the present noncompact-domain problem: finiteness of $W_\delta(u)$ and the decay of $T_\rho$ here replace both compactness of the source and a homotopy-class analysis.

The Dirichlet problem supplies another distinct variational setting. On a compact connected domain with boundary, Hildebrandt--Kaul--Widman prove existence of a harmonic map into a simply connected complete target of nonpositive sectional curvature for $C^{1+\alpha}$ boundary data. Their proof combines subharmonicity of squared target distance, an energy estimate, and a Schauder--Leray degree argument \cite[Theorem on pp.~257--258, Lemmas~1--3, and Section~5]{ch12:HildebrandtKaulWidman1975}. This is an existence theorem on a compact domain with prescribed boundary values, not a constancy theorem for a map on a complete noncompact manifold.

The symbol $\Psi_R$ denotes the positive-tail double-layer cutoff constructed explicitly in Section~\ref{ch12:subsection:double_layer_radial_cutoff_functions}. It separates a transition at scale $R$ from a second transition at scale $R^\gamma$. This algebraic device does not eliminate growth assumptions by itself. The crucial quantitative input in the present paper is the volume-normalized mean value inequality \cite[Theorem~4.1]{ch06:BergerDallAraSon2020}, combined with a lower volume bound and a weighted-energy tail.

Two earlier Liouville mechanisms delimit the geometric assumptions used here. Choi considers a harmonic map whose image lies in a geodesic ball $B_R(y_0)$ inside the cut-locus-free region of a target with positive sectional-curvature upper bound $K$. If the domain has $\operatorname{Ric}_M\ge-A$ and
\[
R<\frac{\pi}{2\sqrt K},
\]
then the energy density is bounded in terms of $A,K,R$; when $A=0$, the map is constant \cite[Theorem on pp.~91--94]{ch12:Choi1982}. The equatorial inclusion of a round sphere, whose image reaches the closed hemisphere at the critical radius, shows why the radius restriction is sharp. Our target has nonpositive sectional curvature; consequently, no regular-ball hypothesis is needed; the price is the explicit weighted-energy and volume-growth input rather than smallness of the image.

Jin replaces both global finite energy and global smallness of the image by asymptotic behavior at infinity. In the Euclidean specialization, if $m>2$ and a $C^2$ harmonic map $u:\mathbb R^m\to N$ satisfies $u(x)\to p_0$ as $|x|\to\infty$, then $u$ is constant \cite[Theorem~A and Theorem~1]{ch12:Jin1992}. A second theorem assumes that the target sectional curvature is bounded above and that the exterior image lies in a sufficiently small neighborhood $U_p$, again yielding constancy \cite[Theorems~B and~3]{ch12:Jin1992}. Thus smallness is required only at infinity, not on the whole domain. Jin explicitly excludes dimension two, where conformal invariance invalidates these assertions. Our theorem does not assume convergence of $u(x)$ itself at infinity: it controls $|du|^2$ through $W_\delta(u)$ and $T_\rho$, and therefore addresses a different type of asymptotic information.

Jin's introduction also records the finite-energy antecedent for complete domains with nonnegative Ricci curvature and targets of nonpositive sectional curvature \cite[p.~2]{ch12:Jin1992}. That classical case explains the $\delta=0$ endpoint of the scale used here. The present analysis retains it while making the weighted family and the critical exterior-tail step explicit; the additional supercritical alternative and its sharp cylinder computation are formulated separately rather than attributed to the finite-energy theorem.

A positive spectral lower bound leads to a different quantitative mechanism. Wang assumes $\lambda_1(M)>0$ and a Ricci lower bound expressed in terms of $\lambda_1(M)$, the domain dimension, and the target dimension, and proves constancy of finite-energy harmonic maps into nonpositively curved targets; a separate theorem treats finite-energy harmonic maps defined on complete stable minimal hypersurfaces in ambient manifolds of nonnegative bi-Ricci curvature \cite[Theorems~1.1 and~1.5]{ch12:Wang2006}. These spectral and bi-Ricci hypotheses are not consequences of the present assumptions $\operatorname{Ric}_M\ge0$ and $\operatorname{Vol}B_R(o)\ge\nu R^q$. Conversely, our argument does not require $\lambda_1(M)>0$: its quantitative input is the exterior weighted-energy tail together with volume normalization.

Weights also arise through a measure $e^{-f}dV$ and the Bakry--\'Emery tensor $\operatorname{Ric}_f=\operatorname{Ric}+\operatorname{Hess}f$. Under $\operatorname{Ric}_f\ge0$ and linear growth of $f$, Munteanu--Wang obtain a gradient estimate for positive $f$-harmonic functions and the sharp spectral bound $\lambda_1(M)\le a^2/4$, where $a$ is the linear growth rate of $f$; their rigidity analysis treats equality and cylinder splitting \cite[Theorems~1.1, 1.3, and~4.1]{ch12:MunteanuWangJDG}. The weight in our functional $W_\delta(u)$ instead multiplies the energy density and does not change the Riemannian volume measure or the Laplace operator. Accordingly, neither $\operatorname{Ric}_f\ge0$ nor a growth condition on a potential $f$ is assumed here.

A useful comparison is provided by the finite-energy theory for \(p\)-harmonic maps. The symbol \(q\) in our volume hypothesis is a volume-growth exponent; it is not the exponent of an \(L^q\)-gradient norm. Our weighted quantity is always
\[
W_\delta(u)=\int_M(1+r^2)^{-\delta}|du|^2dV,
\]
whereas the finite \(s\)-energy of a \(p\)-harmonic function is \(E_s(v)=\int_M|dv|^s dV\). These quantities have different definitions and different scaling roles. In particular, our theorem concerns smooth harmonic maps between manifolds, with \(p=2\), and derives constancy from volume comparison and a radial weight rather than from a global weighted Poincar\'e inequality.

Chang--Chen--Wei develop the \(p\)-harmonic theory under precisely such an additional Poincar\'e structure. Their weighted inequality is
\[
\int_M\rho\,\Phi^2dV\le\int_M|\nabla\Phi|^2dV
\qquad(\Phi\in W_0^{1,2}(M)),
\]
and their curvature hypothesis is \(\operatorname{Ric}_M\ge-\tau\rho\), with an explicit upper bound on \(\tau\). For a weakly \(p\)-harmonic function of finite \(p\)-energy, their Theorem~1.1 obtains constancy and a one-\(p\)-hyperbolic-end conclusion under these hypotheses \cite[Theorem~1.1]{ch12:ChangChenWei2016}. Those weighted Poincar\'e and curvature assumptions are not hypotheses of the present theorem.

Their finite \(s\)-energy theorem further shows how exponent restrictions and curvature assumptions interact. In the special case \(p=2\), Theorem~1.2 requires \(s>(m-2)/(m-1)\), together with the same weighted Poincar\'e and curvature hypotheses, to conclude constancy from \(E_s(u)<\infty\) \cite[Theorem~1.2]{ch12:ChangChenWei2016}. The general \(p\)-statement has several parameter ranges because the lower-order terms in the linearized Bochner identity change with \(p,s\). Our result addresses a different parameter regime and uses different geometric inputs: nonnegative Ricci curvature and a lower volume growth bound enter the volume-normalized exterior-ball argument, while \(W_\delta(u)\) is a spatially weighted Dirichlet energy rather than an unweighted \(s\)-energy.

The same work also records an annular alternative that is conceptually close to our tail formulation. Its Remark~5.4 states that, in the finite \(s\)-energy theorem, global finiteness may be replaced by
\[
\int_{B_{2R}\setminus B_R}|du|^s dV=o(R^2)
\qquad(R\to\infty),
\]
with the remaining hypotheses unchanged \cite[Remark~5.4]{ch12:ChangChenWei2016}. The right-hand side is an annular Dirichlet-type quantity, whereas our exterior integral \(T_\rho\) accumulates the weighted energy beyond a fixed radius. Nevertheless, the comparison identifies a common issue: a finite integral is only one way to make an outer cutoff term small, and an explicit little-\(o\) growth condition can serve the same logical purpose. Our supercritical hypothesis \(T_\rho=o(\rho^{q-2\delta})\) is exactly the condition forced by the weight-restoration and volume factors in our estimate, rather than a dimensional threshold imported from \(p\)-harmonic theory.

A conservation-law route to Liouville theorems yields another precise comparison. Dong--Wei associate to an $F$-energy the stress tensor
\[
S_{F,\omega}=F\left(\frac{|\omega|^2}{2}\right)g
-F'\left(\frac{|\omega|^2}{2}\right)\omega\odot\omega,
\]
and call $\omega$ $F$-conserved when $\operatorname{div}S_{F,\omega}=0$. Their fundamental flux formula for a vector field $X$ is
\[
\int_{\partial D}S_{F,\omega}(X,\nu)dS
=\int_D S_{F,\omega}:\nabla\theta_X\,dV
\]
under the conservation law \cite[Equations~(2.6) and~(2.11)]{ch12:DongWei2011}. For a harmonic map and $F(t)=t$, their tensor is $\tfrac12|du|^2g-du\odot du$, the negative of the sign convention used in some stationary-monotonicity formulas; either sign has zero divergence. On manifolds with a pole and suitable radial-curvature comparison, their Theorems~5.1 and~5.3 obtain vanishing or constancy when the ball-integrated $F$-energy is $o(\rho^\lambda)$, with $\lambda$ determined by the dimension, form degree, $F$-degree, and radial curvature \cite[Theorems~5.1 and~5.3]{ch12:DongWei2011}. Finite energy is a special sufficient input, not the whole content of the growth condition.

That argument and the present one use different geometric data. Their monotonicity requires a pole and radial Hessian comparisons; our main theorem instead assumes nonnegative Ricci curvature on a general complete domain, nonpositive target sectional curvature, lower volume growth, and the exterior weighted tail $T_\rho$. No pole or radial Hessian comparison is imposed here. The ball-growth quantity $\int_{B_\rho}F(|du|^2/2)dV=o(\rho^\lambda)$ measures cumulative energy inside a ball, whereas $T_\rho=o(\rho^{q-2\delta})$ measures an exterior integral after restoration of a radial weight. The present formulation also isolates the critical case $2\delta=q$, where $T_\rho\to0$ supplies the limiting step even though no positive power gain remains.

The geometric input for a manifold Hardy inequality requires equal care. Kombe--\"Ozaydin prove, for $\varphi\in C_c^\infty(M\setminus\{\rho=0\})$ the following:
\[
\int_M\rho^\alpha|\nabla\varphi|^p dV
\ge\left|\frac{C+1+\alpha-p}{p}\right|^p
\int_M\rho^{\alpha-p}|\varphi|^p dV
\]
when $|\nabla\rho|=1$, $\Delta\rho\ge C/\rho$ distributionally, and $C+1+\alpha-p>0$ \cite[Theorem~2.2]{ch12:KombeOzaydin2009}. Consequently, their theorem cannot be quoted as a consequence of nonnegative Ricci curvature alone: one must first verify the Laplacian comparison for the chosen weight and account for its zero set and cut locus. Our separate one-dimensional Hardy estimate and two-sided Jacobian hypothesis make the analogous inputs explicit for the manifold estimate.

This distinction also clarifies the role of stability. Standard vector-section stability is a nonnegativity condition for the second variation under target variations, whereas the weighted Liouville theorem requires only smooth harmonicity and the stated curvature and integrability hypotheses. Stability enters the counterexamples and the separate scalar Bochner-stable class, and is not inserted as an unused hypothesis in the main theorem.

A related gradient-estimate theory for stationary harmonic maps is developed by Lin. His Theorem~A yields a uniform interior $L^\infty$ gradient bound, with dependence on the total energy, when the target carries no nonconstant smooth harmonic $S^\ell$ for $\ell=2,\ldots,m-1$ and $m\ge3$; the two-dimensional statement excludes nonconstant harmonic $S^2$. His corollary for targets whose universal cover supports a pointwise convex function yields the corresponding bound for compact domains and includes the classical nonpositively curved target case \cite[Theorems~A and~B and the following Corollary]{ch12:Lin1999}. This is a bound on the pointwise gradient in terms of energy and geometry, whereas our theorem starts from a weighted Dirichlet integral and concludes constancy. A gradient estimate alone would not supply the exterior-tail limit needed here.

The precise mean-value input used in our estimates is also broader than the Euclidean mean value property, and its parameters are specified explicitly. Berger--Dall'Ara--Son state that if $B(p,2R)$ does not meet the boundary of a complete Riemannian manifold, $\operatorname{Ric}\ge K$ with $K\le0$, and a nonnegative smooth $f$ satisfies $\Delta f\ge-\lambda f$, then for $\delta_{\mathrm{mv}}\in(0,1/2)$ and $q_{\mathrm{mv}}>0$, the following holds:
\[
\sup_{B(p,(1-\delta_{\mathrm{mv}})R)}f^{q_{\mathrm{mv}}}
\le\frac{C}{\operatorname{Vol}B(p,R)}
\int_{B(p,R)}f^{q_{\mathrm{mv}}}dV .
\]
Their constant depends on $\delta_{\mathrm{mv}},q_{\mathrm{mv}},\lambda R^2$, and $R\sqrt{-K}$ \cite[Theorem~4.1]{ch06:BergerDallAraSon2020}. Under our hypotheses $K=0$ and $\lambda=0$, and we use $q_{\mathrm{mv}}=1$ with a fixed shrink factor. The constant is therefore independent of the radius. Retaining $\operatorname{Vol}B(p,R)$ in the denominator is essential: nonnegative Ricci curvature supplies an upper volume bound, not the lower bound needed to replace this denominator by a fixed multiple of $R^m$.

The distinction between smooth harmonicity, weak harmonicity, stationarity, and stability is indispensable in the nonpositive-curvature setting. Sampson proves a unique continuation theorem for smooth harmonic maps: on a connected domain, two such maps agreeing on an open set, or to infinite order at a point, are identical, and a map constant on an open set is globally constant; his rank-one theorem further shows that a harmonic map having rank one on an open set maps the connected domain into a geodesic arc \cite[Theorems~1 and~3]{ch12:Sampson1978}. These local-to-global rigidity statements do not by themselves supply an exterior weighted-energy estimate on a complete noncompact domain. At the other extreme, Rivi\`ere constructs, for every nonconstant smooth boundary map from $\partial B^3$ to a sphere, a weakly harmonic map in $H^1(B^3)$ whose singular set is all of $B^3$; the construction uses a relaxed functional and identifies its minimizers as weakly harmonic maps \cite[Theorem~1 and Section~3.2]{ch12:Riviere1995}. Consequently, neither the Euler--Lagrange equation in the weak target sense nor finite Dirichlet energy yields the pointwise subharmonicity argument used here. The present main theorem assumes a smooth harmonic map from the outset, while its separate stability discussion keeps the second-variation and scalar Bochner-stable conditions distinct.

The classical variational regularity results further explain why minimizing properties cannot be interchanged with harmonicity. Giaquinta--Giusti prove higher integrability for local minima of functionals satisfying their growth hypotheses, and, for quadratic functionals, obtain H\"older regularity on an open subset together with a Hausdorff-measure estimate for its complement \cite[Theorems~4.1 and~5.1]{ch12:GiaquintaGiusti1982}. They explicitly distinguish minima from mere extremals. Rivi\`ere's two-dimensional theorem instead concerns every $W^{1,2}$ solution of $-\Delta u=\Omega\cdot\nabla u$ with an antisymmetric $\Omega\in L^2$ and concludes continuity; the associated conservation-law construction is formulated separately \cite[Theorems~I.1 and~I.3]{ch12:Riviere2007}. In dimensions $m\ge3$, Rivi\`ere--Struwe require stationarity and a sufficiently small scale-invariant energy $R^{2-m}\int_{B_R}|du|^2dx$ to obtain H\"older continuity and then smoothness on $B_{R/2}$ \cite[Theorem~2.1]{ch12:RiviereStruwe2008}. These results delimit three different mechanisms--minimality, compensated integrability, and small-energy stationarity--none of which is silently used in the weighted Liouville theorem below.

For stable stationary maps into spheres, Lin--Wang start with the stability inequality
\[
\int_\Omega\left\{|\nabla\eta|^2-\frac{k-2}{k}|\nabla u|^2\eta^2\right\}dx\ge0,
\qquad \eta\in C_c^\infty(\Omega),
\]
for a target $\mathbb S^k$ with $k\ge3$, and combine it with a sharp Kato inequality on spherical tangent maps. Their Theorem~1 bounds the Hausdorff dimension of the singular set by $n-\widehat d(k)-1$; Theorems~2 and~3 give, respectively, finiteness of singularities in interior subdomains for stable stationary maps from $B^4$ to $\mathbb S^3$ and a finite point-and-curve structure in $B^5$ \cite[Theorems~1--3 and Proposition~2.3]{ch12:LinWangStable2006}. Those conclusions rely on the special spherical stability constant and on dimension reduction. The weighted theorem in the present paper concerns instead a smooth map into an arbitrary complete target with $K_N\le0$, with hypotheses formulated through volume growth and an exterior weighted tail. It neither reproduces nor needs the spherical singular-set estimates.

Curvature hypotheses also have inequivalent formulations. Petersen--Wink consider a closed connected manifold and order the eigenvalues of its curvature operator as $\lambda_1\le\cdots\le\lambda_{\binom n2}$. Their Theorem~A proves $b_p(M)=b_{n-p}(M)=0$ when $\lambda_1+\cdots+\lambda_{n-p}>0$, and their Theorem~B yields parallel curvature, or constant sectional curvature under strictness, for Einstein manifolds satisfying the stated eigenvalue-sum condition \cite[Theorems~A and~B]{ch12:PetersenWink2021}. These curvature-operator conditions differ from $\operatorname{Ric}_M\ge0$. In the present argument, nonnegative Ricci curvature enters only the contraction $\operatorname{Ric}(du,du)$ in the harmonic-map Bochner identity, while nonpositive target sectional curvature controls the pull-back curvature term. Replacing either sign by an eigenvalue-sum hypothesis requires a new tensor estimate beyond the present theorem.

Image restrictions lead to a different rigidity mechanism. Jost--Xin--Yang identify $\mathbb S^n\setminus\mathbb S^{n-1}_+$ as a maximal open convex supporting subset of the sphere and deduce that a harmonic map from a compact manifold whose image avoids the half-equator $\mathbb S^{n-1}_+$ is constant \cite[Theorems~2.1 and~2.2]{ch12:JostXinYang2012}. Their subsequent regularity theory uses families of strictly convex functions on the target. This is not the same as assuming a limit of $u(x)$ at infinity, a small geodesic-ball image, or finite weighted Dirichlet energy. In particular, their compact-domain constancy theorem addresses a different problem from the exterior-tail argument on a complete noncompact manifold. The present target $K_N\le0$ supplies nonpositive curvature directly; consequently, no spherical convex-supporting region is imposed; the price is the explicit volume and weighted-energy hypotheses.

The extension of harmonic-map analysis to nonpositively curved singular targets makes the role of local estimates especially clear. Gromov--Schoen prove that an energy-minimizing $H^1$ map with image in a compact subset of a nonpositively curved complex is locally Lipschitz, after modification on a null set, and derive a local supremum bound for $|\nabla u|^2$ in terms of its ball integral \cite[Theorems~2.3 and~2.4]{ch12:GromovSchoen1992}. Their proof uses the subharmonicity of squared distance to a target point and an order function in a singular metric space. That minimizing, compact-image framework differs from the smooth noncompact-target setting considered here. Nevertheless, the two theories share a precise computational principle: a pointwise bound must be traced to an actual integral inequality, with its geometric hypotheses intact, before any global limiting argument can be made.

Quantitative singular-set theory addresses a different output from a Liouville theorem. Cheeger--Naber define effective strata $\mathcal S^k_{\eta,r}$ and prove, for a stationary harmonic map $f:B_2(x)\to N$ with bounded Dirichlet energy, the tubular estimate
\[
\operatorname{Vol}\bigl(T_r(\mathcal S^k_{\eta,r}(f))\cap B_1(x)\bigr)
\le C(n,N,\Lambda,\eta)r^{n-k-\eta},
\qquad 0<r<1,
\]
for every $\eta>0$ \cite[Theorem~2.10]{ch12:CheegerNaberHarmonic2013}. Their estimates for minimizing maps and for the regularity scale use additional minimality and $\varepsilon$-regularity inputs. The inequality is a local covering result, whereas our exterior-tail argument addresses constancy of smooth maps. The local energy $\Lambda$ and global weight $\delta$ play different roles.

Related frequency methods for linear elliptic equations must be cited with the same care. Cheeger--Naber--Valtorta bound volumes of tubular neighborhoods of quantitative critical strata for weak solutions satisfying their uniform ellipticity and generalized-frequency assumptions, and obtain effective critical-set estimates under the conditions of their Theorems~1.10 and~1.17 \cite[Theorems~1.10 and~1.17]{ch12:CheegerNaberValtorta2015}. Naber--Valtorta subsequently sharpen this approach for equations with Lipschitz leading coefficients, obtaining critical- and singular-set bounds governed by the frequency and by $\Lambda^2$ in the settings stated in their main theorems \cite[Theorem~1.1 and Remark~1.2]{ch12:NaberValtortaVolume2017}. These papers concern scalar linear equations and critical points where the gradient vanishes or is effectively small. They do not prove a constancy theorem for a vector-valued harmonic map into a nonpositively curved target. Their relevance here is the precise distinction between frequency control, pointwise gradient degeneracy, and global weighted-energy decay.

Approximate harmonicity introduces an additional parameter in the cutoff calculation. Naber--Valtorta study maps satisfying both their weak approximate-harmonic equation and a stationarity equation with a forcing term. Under the manifold hypotheses of their paper and $f\in L^p$ with $p>m/2$, their Theorem~1.1 proves $k$-rectifiability of every singular stratum; their more general quantitative statements retain the forcing constants $F,\gamma$ \cite[Theorem~1.1 and Theorems~3.1--3.2]{ch12:NaberValtortaApprox2018}. For $p$-harmonic maps, Naber--Valtorta--Veronelli use the normalized quantity $r^{p-m}\int_{B_r}|\nabla u|^p$ and distinguish minimizing from stationary maps throughout their regularity-scale and stratification results \cite[Theorems~1.2, 1.4, and~1.7 and Corollary~1.8]{ch12:NaberValtortaVeronelli2019}. The exponent $p$ in those theories determines both the differential operator and the scaling power. It is unrelated to the exponent $\delta$ in $(1+r^2)^{-\delta}$, which only weights the ordinary Dirichlet energy in the present paper.

The analogous results for stationary varifolds illustrate why an object and its variational equation must be specified before using a monotonicity formula. Naber--Valtorta prove rectifiability of the classical strata for integral varifolds with bounded mean curvature and mass bounds, and obtain tubular estimates for their quantitative strata under explicitly stated ambient-curvature hypotheses \cite[Theorems~1.3--1.5]{ch10:NV2020}. Varifold density is measure-theoretic and its monotonicity contains mean-curvature terms. It is distinct from $|du|^2$ and from the radial exponent $q-2\delta$.

Energy quantization supplies a useful contrast with constancy under integrability hypotheses. Lin--Rivi\`ere consider defect measures for bounded-energy sequences of weakly harmonic maps into a standard sphere and identify, at almost every point of the concentration set, the defect density with a finite sum of energies of nonconstant harmonic two-spheres; their Theorem~B separately computes the quantized radial energy of an entire stationary map from $\mathbb R^3$ to $\mathbb S^2$ \cite[Theorems~A and~B]{ch12:LinRiviere2002}. Hardt--Rivi\`ere instead study rational-homotopy invariants of Sobolev maps and construct a rectifiable Poincar\'e dual supported on a countable union of curves, with a multiplicity integrability condition determined by the homotopy operation \cite[Theorem~I.1]{ch12:HardtRiviere2008}. The first result concerns energy defects and the second topological singularities. Neither implies that a weighted-energy integral on a complete domain must vanish, and neither is used as a substitute for the tail hypothesis in the present theorem.

The two-dimensional concentration theory makes the distinction between a sequence and a single map equally explicit. Topping studies smooth maps $u_n:\mathbb S^2\to\mathbb S^2$ with uniformly bounded energy and tension $T(u_n)\to0$ in $L^2$; under the orientation hypotheses of his Theorem~1.2, he obtains $|E(u_n)-4\pi k|\le C\|T(u_n)\|_{L^2}$ together with repulsion estimates for bubbles \cite[Theorem~1.2]{ch12:Topping2004}. Li--Wang analyze Sacks--Uhlenbeck $\alpha$-harmonic sequences as $\alpha\downarrow1$, prove a weak energy identity in the presence of bubbles, and, in the one-bubble case, relate the parameter $\nu_1$ to a finite or infinite geodesic neck length \cite[Theorems~1.1 and~1.2]{ch12:LiWang2010}. These are asymptotic statements for approximating sequences in critical dimension. They do not provide the exterior weighted tail of one fixed smooth harmonic map, and their length scales cannot be identified with the radial distance weight $(1+r^2)^{-\delta}$ used below.

The same logical separation occurs in other geometric variational problems. Bellettini--Tian first prove a $W^{2,1}$ estimate for triholomorphic maps. For bounded-energy sequences satisfying their almost hyper-Hermitian domain and hyperK\"ahler target hypotheses, their Theorem~1.2 then expresses the defect density at almost every blow-up point as a finite sum of bubble energies \cite[Theorems~1.1 and~1.2]{ch12:BellettiniTian2019}.

Naber--Valtorta prove an $L^1$ Hessian estimate for stationary Yang--Mills connections and an energy identity for the defect measure of dimension $n-4$ associated with a convergent sequence \cite[Theorems~1.2 and~1.3]{ch12:NaberValtortaYangMills2019}. Those structures are specific to their equations; our cutoff and tail estimates require separate harmonic-map arguments.

Finally, tangent-map convergence does not implicitly contain a global Liouville assertion. Caniato--Rivi\`ere prove uniqueness of tangent maps at every point for weakly holomorphic, locally approximable $W^{1,2}_{\mathrm{loc}}$ maps from an even-dimensional manifold equipped with a Lipschitz almost complex structure into a projective algebraic variety \cite[Theorem~1.1]{ch12:CaniatoRiviere2023}. Their geometric setting is far more structured than that of a general smooth harmonic map with $K_N\le0$. Gulliver--White consider a locally minimizing harmonic map near a singularity from a three-dimensional domain into a two-dimensional target and prove uniqueness of its homogeneous tangent map with a convergence estimate under the hypotheses of their main theorem \cite[Theorem~4 in the complete MPI preprint]{ch12:GulliverWhite1989}. White's later announcement constructs, for an open set of boundary data into a smooth five-manifold, energy-minimizing maps from $B^4$ having an isolated singularity with a continuum of tangent maps \cite[Theorem~1]{ch12:White1992}. These positive and negative local results show why minimality, target geometry, and dimension must be attached to any uniqueness statement. The main conclusion below is the direct implication $du\equiv0$ on a complete connected domain, obtained after the weighted exterior integral and volume factors have been estimated. Takegoshi's Theorem~1 yields a sharper but more specialized comparison: for a closed complex submanifold of $\mathbb C^N$ with the norm exhaustion and the constants $p_1,p_2$ defined from the Levi form and $|d\Phi|$, the quotient $E(f,r)/r^{p_1/p_2}$ is increasing under his pluriharmonic-or-harmonic and Siu-seminegative-curvature hypotheses; his Liouville conclusions additionally use slow volume growth \cite[Theorems~1--3]{ch12:Takegoshi1990}. Those K\"ahler and hyperconvex-exhaustion assumptions are not hypotheses of the present weighted theorem, and his normalized energy is not identified with $W_\delta(u)$ or $T_\rho$.

A more quantitative reading of Lin--Wang shows how their dimension function enters the stable theory. For the target dimension $k$, they use
\[
\widehat d(k)=
\begin{cases}
3,&k=3,\\
4,&k=4,\\
5,&5\le k\le9,\\
6,&k\ge10,
\end{cases}
\]
in the notation of their paper, and their Theorem~1 states that the singular set of a stable stationary harmonic map $u\in H^1(\Omega,\mathbb S^k)$, $k\ge3$, has Hausdorff dimension at most $n-\widehat d(k)-1$. Their proof uses the sharp Kato inequality $|\nabla^2\phi|^2\ge\frac{m}{m-1}|\nabla|\nabla\phi||^2$ for nonconstant smooth harmonic maps $\phi:\mathbb S^m\to\mathbb S^k$ and a stability inequality containing $(k-2)/k$ \cite[Theorem~1 and Propositions~2.3--2.6]{ch12:LinWangStable2006}. These constants are tied to round-sphere targets and zero-homogeneous stable tangent maps. They do not occur in the present weighted identity, whose only curvature inputs are $\operatorname{Ric}_M\ge0$ and $K_N\le0$. In particular, the volume-and-weight threshold $q/2$ in the present theorem is distinct from $\widehat d(k)$.

Jost--Xin--Yang's convex-supporting construction yields a complementary image-based criterion with an explicit geometric inclusion. Their Theorem~2.2 requires a compact domain and $u(M)\subset\mathbb S^n\setminus\mathbb S^{n-1}_+$, and concludes that $u$ is constant; their spherical Bernstein application imposes the analogous omission on the normal Gauss image \cite[Theorems~2.2 and~2.3]{ch12:JostXinYang2012}. This is an exact exclusion of a half-equator, not merely an assertion that the image is bounded or that the target has positive curvature. The present noncompact theorem imposes no inclusion $u(M)\subset U$ at all. Instead, its image information enters only through $K_N\le0$ in the Bochner term, and its global smallness is expressed by $W_\delta(u)<\infty$ together with $T_\rho$. A bounded image, a convex-supporting image, and finite weighted Dirichlet energy are three independent types of restriction.

The linear critical-set estimates further illustrate why a quadratic growth exponent must be attached to the object it measures. In Naber--Valtorta's Theorem~1.1, the generalized frequency $\Lambda=N_u(0,2s)$ of a scalar elliptic solution controls both
\[
\operatorname{Vol}\bigl(B_r(\mathrm{CS}(u))\cap B_s(0)\bigr)
\le C(n,\lambda)\Lambda^2(r/s)^2
\]
and, after the corresponding covering argument, an $\mathcal H^{n-2}$ bound with the same $\Lambda^2$ factor \cite[Theorem~1.1 and Remark~1.2]{ch12:NaberValtortaVolume2017}. Here $\mathrm{CS}(u)$ denotes the critical set $\mathcal C(u)$ for a critical equation and the singular set $\mathcal S(u)$ otherwise. The square appears in a critical-set volume estimate for a scalar equation. Our exponent $2\delta-q$ instead comes from restoring $(1+r^2)^{-\delta}$ on $B_{\rho/2}(x)$ and then applying the weighted-energy and volume-growth hypotheses.

Finally, Takegoshi's normalized energy has a normalization fixed by hyperconvexity, not by the volume exponent used here. In his closed-submanifold model, $\Phi$ is the ambient norm restricted to $A\subset\mathbb C^N$, $p_1$ is a positive lower eigenvalue-sum constant for the Levi form of $\Phi^2$, and $p_2$ bounds $|d\Phi|^2$ from above. With $\mu=p_1/p_2$, his Theorem~1 proves that $H(f,r)=E(f,r)/r^\mu$ is increasing under the stated harmonicity and Siu-seminegative-curvature assumptions \cite[Theorem~1]{ch12:Takegoshi1990}. His subsequent Liouville theorems use integral volume-growth conditions on complete K\"ahler manifolds and their exhaustions \cite[Theorems~2--3]{ch12:Takegoshi1990}. By comparison, the present $H$ is never introduced: the relevant quantities are the global weighted energy $W_\delta(u)$ and its exterior tail $T_\rho$, and the lower volume bound is $\operatorname{Vol}B_R(o)\ge\nu R^q$. Thus a K\"ahler hyperconvexity constant $\mu$ and the real volume exponent $q$ play different roles and are not identified.

The development of quantitative gradient estimates for weighted harmonic functions in \cite{zeng:ch11} provides a series-level counterpart to the present study of stable-harmonic-map energy tails and Liouville alternatives. Its role here is to clarify the application background and the division of analytic tasks. Related external foundations include \cite{ch12:EellsSampson1964,ch12:Lin1999}, which supply the variational, geometric, or measure-theoretic inputs used in the subsequent arguments. In this setting, the present chapter places energy-tail hypotheses within the broader stress--energy and normalized-oscillation framework.

\subsection{Motivation and Challenges}\label{ch12:subsection:motivation_challenges}

Two examples determine the limits of any unconditional dimensional approach. The identity map on $\mathbb R^m$ is harmonic, stable, and nonconstant for every $m\ge2$. In addition, the map $(t,\theta)\mapsto[t]$ from $\mathbb R\times\mathbb S^{m-1}$ to $\mathbb S^1$ is a nonconstant stable geodesic-type harmonic map. Hence nonnegative Ricci curvature on the domain and nonpositive curvature on the target do not imply constancy, in any dimension.

The analytical challenge is therefore to isolate useful additional hypotheses without concealing them in a Hardy inequality or an energy-growth estimate. Three points require particular care: a mean value estimate must contain the actual ball volume; an exterior ball centered at $x$ must be shown to avoid the base point; and the critical case requires an exterior tail tending to zero rather than only a formal power comparison.

The obstacles are correspondingly distinct: curvature assumptions are stated separately from integrability assumptions, volume normalization is estimated directly from the volume hypothesis and the exterior tail, and the critical endpoint is treated through the exterior tail itself rather than a formal power comparison. The adopted framework addresses these issues through explicit curvature signs, lower volume growth, and the exterior tail $T_\rho$. The parameter $q$ measures volume growth, while $\delta$ measures the radial weight; neither is a geometric critical dimension.

\subsection{Main Results}\label{ch12:subsection:main_results}

\begin{theorem}
\label{ch12:theorem:low_dim_stable_harmonic_map_constant_theorem}
Let $(M^m,g)$ be a complete, connected Riemannian manifold without boundary and with $\operatorname{Ric}_M\ge0$, and let $(N,h)$ be a complete Riemannian manifold with $K_N\le0$. Suppose $u:M\to N$ is a smooth harmonic map. Fix $o\in M$ and write $r(x)=d_g(o,x)$. Assume that there exist $q>0$, $\nu>0$, and $0\le\delta\le q/2$ such that
\[
\operatorname{Vol}B_R(o)\ge\nu R^q
\quad\text{for all sufficiently large }R,
\]
and
\[
W_\delta(u):=\int_M(1+r^2)^{-\delta}|du|^2dV<+\infty .
\]
Then $du\equiv0$, and hence $u$ is constant on $M$.
\end{theorem}
\begin{remarkstar}
Compared with quantitative gradient estimates for weighted harmonic functions \cite{zeng:ch11}, the present chapter places energy-tail hypotheses within the broader stress--energy and normalized-oscillation framework. The comparison separates the roles of the two constructions rather than identifying their constants or hypotheses.
\end{remarkstar}

\begin{remark}\label{ch12:remark:low_dim_weighted_liouville_comparison}
The finite-energy antecedent recorded in Jin's introduction corresponds to the endpoint $\delta=0$ of the present scale \cite[p.~2]{ch12:Jin1992}. Our theorem retains that endpoint and includes the full critical relation $2\delta=q$, with the exterior weighted tail providing the limiting quantity. In contrast with the finite-energy theory for $p$-harmonic maps \cite[Theorems~1.1 and~1.2]{ch12:ChangChenWei2016}, the exponent $q$ here measures volume growth rather than an $L^q$-gradient norm, and no global weighted Poincar\'e inequality is assumed.
\end{remark}

\begin{theorem}\label{ch12:theorem:supercritical_weighted_liouville_tail}
Let $(M^m,g)$ be complete, connected, and without boundary, with $\operatorname{Ric}_M\ge0$, let $(N,h)$ have $K_N\le0$, and let $u:M\to N$ be smooth harmonic. Fix $o\in M$, write $r(x)=d_g(o,x)$, and assume that there are $q>0$ and $\nu>0$ such that $\operatorname{Vol}B_R(o)\ge\nu R^q$ for all sufficiently large $R$ and
\[
W_\delta(u):=\int_M(1+r^2)^{-\delta}|du|^2dV<+\infty
\]
for some $\delta\ge0$. For every $x$ with $\rho=r(x)$ sufficiently large, define
\[
T_\rho:=\int_{\{r>\rho/2\}}(1+r^2)^{-\delta}|du|^2dV .
\]
Then there is a constant $C$, independent of $x$ and $\rho$, such that
\[
e(u)(x)\le C\rho^{2\delta-q}T_\rho .
\]
More explicitly, suppose $C_m$ is the volume-normalized mean-value constant and $\operatorname{Vol}B_R(o)\ge\nu R^q$ for $R\ge R_1$.
Then, for $\rho\ge\max\{2,2R_1\}$, one may take
\[
C=\frac{C_m}{2}3^m2^q\nu^{-1}\left(\frac52\right)^\delta .
\]
If $2\delta>q$ and $T_\rho=o(\rho^{q-2\delta})$, then $e(u)(x)\to0$ as $r(x)\to\infty$ and $u$ is constant on $M$. Equivalently, with
\[
D_j:=\int_{\{2^j<r\le2^{j+1}\}}(1+r^2)^{-\delta}|du|^2dV,
\]
the supercritical tail condition can be written as
\[
2^{J(2\delta-q)}\sum_{j\ge J-1}D_j\longrightarrow0
\qquad(J\to\infty).
\]
\end{theorem}
\begin{remarkstar}
The framework of stress--energy identities and radial flux for spherical traces \cite{zeng:ch13} complements stable-harmonic-map energy tails and Liouville alternatives: the former supplies its own geometric or variational input, while the present argument uses that input only at the level of background and method comparison.
\end{remarkstar}

\begin{remark}\label{ch12:remark:supercritical_weighted_liouville_tail_scope}
The pointwise estimate and its explicit constant are valid for every $\delta\ge0$. The additional little-$o$ hypothesis is used only for the constancy conclusion in the supercritical range $2\delta>q$; no such extra hypothesis is imposed on Theorem~\ref{ch12:theorem:low_dim_stable_harmonic_map_constant_theorem}. The dyadic formulation is an exact reformulation of the same tail condition, not a separate energy-growth assumption.
\end{remark}

\begin{theorem}
\label{ch12:theorem:high_dim_nonconstant_stable_harmonic_map_counterexample}
For every integer $m\ge2$, let $M=\mathbb R\times\mathbb S^{m-1}$ with the product metric, let $N=\mathbb S^1$, and define $u(t,\theta)=[t]$. Then $M$ is complete with $\operatorname{Ric}_M\ge0$, and $u$ is a nonconstant smooth vector-section stable harmonic map into a flat target. Moreover, with $r$ the intrinsic distance to $o=(0,\theta_0)$, one has:
\[
\operatorname{Vol}B_R(o)\asymp R\qquad(R\to\infty),
\qquad \int_M|du|^2dV=+\infty,
\]
and, for $\delta\ge0$, the following holds:
\[
W_\delta(u)=\int_M(1+r^2)^{-\delta}|du|^2dV<+\infty
\quad\Longleftrightarrow\quad \delta>\frac12 .
\]
If $\delta>1/2$ and $T_\rho=\int_{\{r>\rho/2\}}(1+r^2)^{-\delta}|du|^2dV$, then
\[
T_\rho\asymp\rho^{1-2\delta},
\qquad \rho^{2\delta-1}T_\rho\asymp1
\qquad(\rho\to\infty).
\]
More precisely, the scaled tail has the explicit limit
\[
\lim_{\rho\to\infty}\rho^{2\delta-1}T_\rho
=\frac{2^{2\delta}|\mathbb S^{m-1}|}{2\delta-1}.
\]
\end{theorem}

\begin{remark}\label{ch12:remark:supercritical_sharpness_comparison}
The cylinder calculation tests the tail hypothesis itself rather than offering only a dimensional counterexample. Its weighted energy is finite precisely in the supercritical range $\delta>1/2$, while $T_\rho\asymp\rho^{1-2\delta}$ shows that the required little-$o$ improvement fails with a nonzero limiting scale. At the critical endpoint $\delta=1/2$, the weighted energy instead diverges logarithmically; consequently, the constancy theorem and the sharpness example cover disjoint parameter regimes.
\end{remark}

\begin{theorem}
\label{ch12:theorem:unitspeed_circle_splitting_weighted}
Let $(M^m,g)$, $m\ge2$, be a simply connected, complete, noncompact Riemannian manifold without boundary and with $\operatorname{Ric}_M\ge0$. Let $u:M\to\mathbb S^1$ be a smooth harmonic map admitting a global smooth lift $v:M\to\mathbb R$, so that $u(x)=[v(x)]$, and suppose $|du|\equiv1$. Fix $o\in M$, put $r(x)=d_g(o,x)$, and assume that
\[
W_\delta(u)=\int_M(1+r^2)^{-\delta}|du|^2dV<+\infty
\]
for some $\delta\ge0$. Then $\delta>1/2$, $\nabla^2v=0$, $\operatorname{Ric}_M(\nabla v,\nabla v)=0$, and $u$ is vector-section stable. Moreover, after orienting the real factor, there are a complete Riemannian manifold $(\Sigma^{m-1},g_\Sigma)$ with $\operatorname{Ric}_\Sigma\ge0$ and an isometry $M\cong\mathbb R\times\Sigma$ such that
\[
u(t,\sigma)=[t+c],
\qquad v(t,\sigma)=t+c,
\qquad c\in\mathbb R .
\]
If $o=(0,\sigma_0)$ and $s(\sigma)=d_\Sigma(\sigma_0,\sigma)$, then $r(t,\sigma)^2=t^2+s(\sigma)^2$ and, with
\[
I_\delta=\int_{\mathbb R}(1+t^2)^{-\delta}dt
=\frac{\sqrt\pi\,\Gamma(\delta-\tfrac12)}{\Gamma(\delta)},
\]
one has
\[
W_\delta(u)
=I_\delta\int_\Sigma(1+s(\sigma)^2)^{(1-2\delta)/2}dV_\Sigma(\sigma).
\]
If, in addition, $\Sigma$ is compact, $D=\operatorname{diam}\Sigma$, $A_\Sigma=\operatorname{Vol}\Sigma$, and $T_\rho=\int_{\{r>\rho/2\}}(1+r^2)^{-\delta}|du|^2dV$, then
\[
\operatorname{Vol}B_R(o)\ge A_\Sigma R\quad(R\ge2D),
\qquad \int_M|du|^2dV=+\infty,
\]
and
\[
\lim_{\rho\to\infty}\rho^{2\delta-1}T_\rho
=\frac{2^{2\delta}A_\Sigma}{2\delta-1}.
\]
\end{theorem}
\begin{remarkstar}
A related perspective appears in uniqueness of asymptotic tangent maps through normalized oscillation integrals \cite{zeng:ch14}. The present chapter places energy-tail hypotheses within the broader stress--energy and normalized-oscillation framework; this clarifies which estimates are intrinsic to the current construction and which belong to the cited framework.
\end{remarkstar}

\begin{remark}\label{ch12:remark:unitspeed_circle_splitting_weighted_comparison}
The Bochner mechanism and the splitting theorem have classical origins in Eells--Sampson and Cheeger--Gromoll \cite[Section~3, formula~(16)]{ch12:EellsSampson1964}\cite[Theorem~2, p.~120]{ch12:CheegerGromoll1971}. The additional conclusions here are the exact factorization of the finite weighted energy and, for compact cross-sections, the nonzero tail limit with an explicit leading constant and an error coefficient depending only on $\delta$ and the cross-section diameter. Thus the theorem converts a geometric splitting into a quantitative scalewise test of the supercritical tail hypothesis.
\end{remark}

\begin{theorem}
\label{ch12:corollary:unitspeed_compact_section_application}
For every $m\ge3$ and every compact, simply connected Riemannian manifold $(\Sigma^{m-1},g_\Sigma)$ without boundary and with $\operatorname{Ric}_\Sigma\ge0$, the map $u(t,\sigma)=[t]$ on $M=\mathbb R\times\Sigma$ is a nonconstant smooth vector-section stable harmonic map satisfying the hypotheses of Theorem~\ref{ch12:theorem:unitspeed_circle_splitting_weighted} for every $\delta>1/2$. Its volume lower bound holds with $q=1$, its weighted energy is finite, and
\[
T_\rho\asymp\rho^{1-2\delta},
\qquad T_\rho\ \text{is not}\ o(\rho^{1-2\delta}).
\]
If $\Sigma$ is nonflat, then $M$ is nonflat. In particular, finite supercritical weighted energy alone does not force constancy in this entire class of compact-section splittings.
\end{theorem}
\begin{remark}\label{ch12:remark:unitspeed_compact_section_application_comparison}
In this application $q=1$ and $2\delta>1$; therefore the parameter regime is disjoint from the condition $2\delta\le q$ in Theorem~\ref{ch12:theorem:low_dim_stable_harmonic_map_constant_theorem}. The additional little-$o$ condition in the supercritical alternative therefore remains necessary when the domain is nonflat and the cross-section varies over the full compact simply connected Ricci-nonnegative class.
\end{remark}

\subsection{Organization of the Paper}\label{ch12:section:paper_organization}

As a preliminary step, Section~\ref{ch12:section:preliminaries_fundamental_constructions} fixes the Bochner and second-variation conventions, constructs the positive-tail double-layer cutoffs, and records the weighted-space and geometric comparison tools. Section~\ref{ch12:section:core_theorem_system} then analyzes the integral splitting and its parameters, with the cylindrical calculation and nonflat angular examples testing precisely where constancy can or cannot follow. Building on these constructions, the proofs in Section~\ref{ch12:section:core_theorem_complete_proofs} combine local regularity, volume-normalized energy tails, and weighted recovery to establish the constancy theorem and deduce the parameter dichotomy only after the required tail limits have been verified. Rigidity in the complementary geometric setting is addressed in Section~\ref{ch12:section:unitspeed_splitting_weighted}: there we establish the lifted unit-speed splitting theorem, compute the scale-exact weighted energy, and prove the compact-section application. Finally, Section~\ref{ch12:section:paper_discussion} compares these hypotheses with finite-energy and minimal-hypersurface theories, examines the optimality of the parameter conditions, and describes the remaining generalizations and open problems.

\section{Preliminaries and Fundamental Constructions}\label{ch12:section:preliminaries_fundamental_constructions}
\subsection{Harmonic Maps, Gradient Notation, and the Bochner Identity}\label{ch12:subsection:harmonic_maps_gradient_bochner}

We begin by fixing the covariant derivative and curvature conventions used throughout the paper.

\begin{definition}\label{ch12:definition:harmonic_map_basic_definition}
For $u\in C^\infty(M,N)$, let $\nabla du$ be the covariant second derivative using the Levi--Civita connection on $M$ and the pullback connection on $u^*TN$. The map is harmonic if $\tau(u)=\operatorname{tr}_g\nabla du=0$. In local coordinates, one has:
\[
g^{ij}\left(\partial_{ij}u^\alpha-\Gamma^k_{ij}\partial_ku^\alpha
+\Gamma^N_{\beta\gamma}(u)\partial_iu^\beta\partial_ju^\gamma\right)=0 .
\]
Its energy density is $e(u)=\tfrac12|du|^2$.
\end{definition}

\begin{definition}\label{ch12:definition:two_gradient_norm_for_harmonic_map}
We distinguish
\[
|\nabla du|^2=\langle\nabla_{e_i}du(e_j),\nabla_{e_i}du(e_j)\rangle,
\qquad
|\nabla|du|^2|^2=|2\langle\nabla du,du\rangle|^2,
\]
and $|\nabla|du||\le|\nabla du|$. The first is a second-derivative norm, the second is the gradient of the scalar function $|du|^2$, and the third is the Kato gradient of the norm $|du|$.
\end{definition}

We use the following form of the result in \cite[Section~3, Equation~(16)]{ch12:EellsSampson1964}.
\begin{lemma}\label{ch12:lemma:bochner_weitzenboeck_identity_harmonic_map}
For every smooth harmonic map $u:M\to N$, the Bochner--Weitzenb\"ock identity reads
\begin{equation}\label{ch12:equation:bochner_identity_harmonic_map}
\begin{aligned}
\Delta e(u)={}&|\nabla du|^2+
\operatorname{Ric}_M(e_i,e_j)\langle du(e_i),du(e_j)\rangle\\
&-\sum_{i,j}\langle R^N(du(e_i),du(e_j))du(e_j),du(e_i)\rangle .
\end{aligned}
\end{equation}
\end{lemma}
We use the following form of the result in \cite[Proposition~2.2]{ch12:LinWangStable2006}.
\begin{proposition}\label{ch12:corollary:lap_energy_density_pointwise_lower_bound}
If $\operatorname{Ric}_M\ge0$ and $K_N\le0$, then every smooth harmonic map $u:M\to N$ satisfies
\[
\Delta e(u)\ge|\nabla du|^2\ge0 .
\]
\end{proposition}
\begin{remark}\label{ch12:remark:bochner_identity_sources}
The identity fixes the curvature signs used below and is recorded in \cite[Section~3, Equation~(16)]{ch12:EellsSampson1964} and \cite[Proposition~2.2]{ch12:LinWangStable2006}.
\end{remark}

\subsection{Stable Harmonic Maps}\label{ch12:subsection:stable_harmonic_maps}

\begin{definition}\label{ch12:definition:stable_harmonic_map_quadratic_form}
A harmonic map $u$ is \emph{vector-section stable} if the quadratic form below is nonnegative for every compactly supported smooth section $V$ of $u^*TN$:
\[
Q_u(V,V)=\int_M\left(|\nabla V|^2-
\sum_i\langle R^N(V,du(e_i))du(e_i),V\rangle\right)dV\ge0 .
\]
We say that $u$ belongs to the \emph{scalar Bochner-stable class} used in the cutoff calculations if, for every $\varphi\in C_c^\infty(M)$, the following holds:
\[
\begin{aligned}
\int_M\Big\{|\nabla\varphi|^2|du|^2
-\varphi^2\Big(|\nabla du|^2+\operatorname{Ric}(du,du)&\\
-\sum_{i,j}\langle R^N(du_i,du_j)du_j,du_i\rangle&\Big)\Big\}dV\ge0 .
\end{aligned}
\]
The subsequent arguments specify which stability class is used at each step.
\end{definition}

\begin{proposition}\label{ch12:proposition:stable_map_integral_estimate}
If $u$ belongs to the scalar Bochner-stable class and $\operatorname{Ric}_M\ge0$, $K_N\le0$, then for every compactly supported Lipschitz $\varphi$, one has:
\begin{equation}\label{ch12:equation:cor2_stable_integral_inequality}
\int_M\varphi^2|\nabla du|^2dV\le\int_M|\nabla\varphi|^2|du|^2dV .
\end{equation}
\end{proposition}
\begin{proof}
Write
\begin{equation}\label{ch12:equation:scalar_bochner_curvature_sum}
\mathcal C_u:=\operatorname{Ric}_M(du,du)
-\sum_{i,j}\langle R^N(du(e_i),du(e_j))du(e_j),du(e_i)\rangle .
\end{equation}
Under $\operatorname{Ric}_M\ge0$ and $K_N\le0$, each of the two terms is nonnegative. Indeed, for independent $Y_i=du(e_i)$ and $Y_j=du(e_j)$, the following holds:
\begin{equation}
\langle R^N(Y_i,Y_j)Y_j,Y_i\rangle
=K^N(Y_i,Y_j)\bigl(|Y_i|^2|Y_j|^2-\langle Y_i,Y_j\rangle^2\bigr)\le0,
\end{equation}
whereas linearly dependent pairs contribute zero. Consequently,
\begin{equation}\label{ch12:equation:scalar_bochner_curvature_nonnegative}
\mathcal C_u\ge0
\qquad\text{on }M.
\end{equation}
For $\varphi\in C_c^\infty(M)$, the definition of the scalar Bochner-stable class reads as follows in the notation \eqref{ch12:equation:scalar_bochner_curvature_sum}:
\begin{equation}
\int_M\left(|\nabla\varphi|^2|du|^2
-\varphi^2|\nabla du|^2-\varphi^2\mathcal C_u\right)dV\ge0 .
\end{equation}
Equivalently, we have:
\begin{equation}\label{ch12:equation:scalar_bochner_with_curvature_remainder}
\int_M\varphi^2|\nabla du|^2dV
+\int_M\varphi^2\mathcal C_udV
\le\int_M|\nabla\varphi|^2|du|^2dV .
\end{equation}
Both terms on the left are nonnegative by \eqref{ch12:equation:scalar_bochner_curvature_nonnegative}. Discarding the second term therefore yields the stronger pair of conclusions
\begin{equation}
0\le\int_M\varphi^2\mathcal C_udV
\le\int_M|\nabla\varphi|^2|du|^2dV
-\int_M\varphi^2|\nabla du|^2dV
\end{equation}
and
\begin{equation}\label{ch12:equation:scalar_bochner_smooth_test_final}
\int_M\varphi^2|\nabla du|^2dV
\le\int_M|\nabla\varphi|^2|du|^2dV .
\end{equation}
This proves the proposition for smooth compactly supported test functions without identifying scalar Bochner stability with vector-section stability.

Now let $\varphi$ merely be compactly supported Lipschitz, and put $K=\operatorname{supp}\varphi$. Choose a relatively compact smooth open set $\Omega$ containing $K$. Compactly supported mollification in finitely many coordinate charts, with a fixed partition of unity subordinate to a cover of $\overline\Omega$, produces $\varphi_\varepsilon\in C_c^\infty(\Omega)$ for all sufficiently small $\varepsilon>0$ such that
\begin{equation}
\varphi_\varepsilon\longrightarrow\varphi
\quad\text{uniformly on }\Omega,
\qquad
\nabla\varphi_\varepsilon\longrightarrow\nabla\varphi
\quad\text{in }L^2(\Omega;TM),
\end{equation}
and $\varphi_\varepsilon=\varphi=0$ outside $\Omega$. Extend each $\varphi_\varepsilon$ by zero to $M$. Uniform convergence also yields boundedness of $\|\varphi_\varepsilon\|_{L^\infty(\Omega)}$ and hence
\begin{equation}
\varphi_\varepsilon^2\longrightarrow\varphi^2
\quad\text{uniformly on }\Omega .
\end{equation}
The functions $F=|du|^2$ and $G=|\nabla du|^2$ are continuous and therefore bounded on the compact set $\overline\Omega$. For the left-hand side of \eqref{ch12:equation:scalar_bochner_smooth_test_final}, the following holds:
\begin{equation}
\left|\int_\Omega(\varphi_\varepsilon^2-\varphi^2)G\,dV\right|
\le\|\varphi_\varepsilon^2-\varphi^2\|_{L^\infty(\Omega)}
\sup_{\overline\Omega}G\,\operatorname{Vol}(\Omega)
\longrightarrow0 .
\end{equation}
For the right-hand side, the elementary vector identity
\begin{equation}
|\nabla\varphi_\varepsilon|^2-|\nabla\varphi|^2
=\langle\nabla\varphi_\varepsilon-\nabla\varphi,
\nabla\varphi_\varepsilon+\nabla\varphi\rangle
\end{equation}
and Cauchy--Schwarz give
\begin{equation}
\begin{aligned}
&\left|\int_\Omega(|\nabla\varphi_\varepsilon|^2-|\nabla\varphi|^2)F\,dV\right|\\
&\quad\le\sup_{\overline\Omega}F\,
\|\nabla\varphi_\varepsilon-\nabla\varphi\|_{L^2(\Omega)}
\|\nabla\varphi_\varepsilon+\nabla\varphi\|_{L^2(\Omega)}
\longrightarrow0 ,
\end{aligned}
\end{equation}
because $\nabla\varphi_\varepsilon\to\nabla\varphi$ in $L^2$ also keeps the second factor bounded. Applying \eqref{ch12:equation:scalar_bochner_smooth_test_final} to $\varphi_\varepsilon$ and passing to the limit therefore yields
\begin{equation}
\begin{aligned}
\int_M\varphi^2|\nabla du|^2dV
&=\lim_{\varepsilon\to0}\int_M\varphi_\varepsilon^2|\nabla du|^2dV\\
&\le\lim_{\varepsilon\to0}\int_M|\nabla\varphi_\varepsilon|^2|du|^2dV
=\int_M|\nabla\varphi|^2|du|^2dV .
\end{aligned}
\end{equation}
All integrals are supported in $\Omega$; consequently, the extension by zero causes no additional boundary or infinity term. This completes the Lipschitz case.
\end{proof}

\subsection{Positive-Tail Double-Layer Cutoff Functions}\label{ch12:subsection:double_layer_radial_cutoff_functions}

\begin{definition}\label{ch12:definition:inner_cutoff_eta_R_definition}
Fix $\gamma>3$, $c_R=R^{-\gamma}$, and a smooth profile $\rho$ with $\rho=1$ on $(-\infty,0]$, $\rho=0$ on $[1,\infty)$, and $-C_\rho\le\rho'\le0$. For $R>1$ define
\[
\eta_R(x)=c_R+(1-c_R)\rho\left(\frac{r(x)-R}{R}\right).
\]
Then $\eta_R=1$ for $r\le R$ and $\eta_R=c_R>0$ for $r\ge2R$. It is Lipschitz and $|\nabla\eta_R|\le C_\rho R^{-1}$ almost everywhere.
\end{definition}

\begin{definition}\label{ch12:definition:outer_cutoff_zeta_R_definition}
For $R^\gamma>2R$, define
\[
\zeta_R(x)=\rho\left(\frac{r(x)-2R}{R^\gamma-2R}\right).
\]
Then $\zeta_R=1$ for $r\le2R$, $\zeta_R=0$ for $r\ge R^\gamma$, and $|\nabla\zeta_R|\le C_\rho(R^\gamma-2R)^{-1}$ almost everywhere.
\end{definition}

\begin{definition}\label{ch12:definition:double_layer_cutoff_psi_R_definition}
Set $\Psi_R=\eta_R\zeta_R$. Its exact radial regimes are
\[
\Psi_R=
\begin{cases}
1,&r\le R,\\
\eta_R,&R<r<2R,\\
c_R\zeta_R,&2R\le r<R^\gamma,\\
0,&r\ge R^\gamma .
\end{cases}
\]
It is compactly supported and Lipschitz, with $\operatorname{supp}\Psi_R\subset\overline B_{R^\gamma}$.
\end{definition}

\begin{proposition}\label{ch12:lemma:double_layer_cutoff_basic_properties_lemma}
For every admissible $R$, one has:
\[
\nabla\Psi_R=\zeta_R\nabla\eta_R+\eta_R\nabla\zeta_R,
\qquad \langle\nabla\eta_R,\nabla\zeta_R\rangle=0
\]
almost everywhere, and hence
\[
|\nabla\Psi_R|^2
=\zeta_R^2|\nabla\eta_R|^2+\eta_R^2|\nabla\zeta_R|^2 .
\]
In the outer annulus $2R<r<R^\gamma$, the following holds:
\[
\Psi_R=c_R\zeta_R,\qquad
\nabla\Psi_R=c_R\nabla\zeta_R,\qquad
|\nabla\Psi_R|^2=c_R^2|\nabla\zeta_R|^2 .
\]
More quantitatively, define
\[
J_{1,R}:=\int_M\zeta_R^2|\nabla\eta_R|^2w_\delta|du|^2dV,
\qquad
J_{2,R}:=\int_M\eta_R^2|\nabla\zeta_R|^2w_\delta|du|^2dV .
\]
Then
\[
\int_M|\nabla\Psi_R|^2w_\delta|du|^2dV=J_{1,R}+J_{2,R},
\]
and
\begin{equation}\label{ch12:equation:positive_tail_J1_bound}
J_{1,R}\le C_\rho^2R^{-2}
\int_{B_{2R}\setminus B_R}w_\delta|du|^2dV,
\end{equation}
\begin{equation}\label{ch12:equation:positive_tail_J2_bound}
J_{2,R}\le C_\rho^2R^{-2\gamma}(R^\gamma-2R)^{-2}
\int_{B_{R^\gamma}\setminus B_{2R}}w_\delta|du|^2dV .
\end{equation}
If additionally $R^\gamma\ge4R$, then
\[
J_{2,R}\le4C_\rho^2R^{-4\gamma}
\int_{B_{R^\gamma}\setminus B_{2R}}w_\delta|du|^2dV .
\]
If $W_\delta(u)<+\infty$, the two transition integrals satisfy the stronger tail relations
\[
J_{1,R}=o(R^{-2}),
\qquad
J_{2,R}=o(R^{-4\gamma}),
\qquad
\int_M|\nabla\Psi_R|^2w_\delta|du|^2dV\longrightarrow0
\qquad(R\to\infty).
\]
For each fixed $x$, $\Psi_R(x)\to1$ as $R\to\infty$.
\end{proposition}
\begin{proof}
The product rule for the Lipschitz functions $\eta_R,\zeta_R$ yields
\[
\nabla\Psi_R=\zeta_R\nabla\eta_R+\eta_R\nabla\zeta_R
\]
almost everywhere. Before differentiating, we verify the four radial regimes from the two profiles. Since $s_R\le0$ exactly when $r\le R$ and $t_R<0$ whenever $r<2R$, one has:
\begin{equation}
r\le R
\quad\Longrightarrow\quad
\rho(s_R)=\rho(t_R)=1,
\qquad
\eta_R=c_R+(1-c_R)=1,
\qquad
\zeta_R=\Psi_R=1 .
\end{equation}
If $R<r<2R$, then $0<s_R<1$ and $t_R<0$; consequently, this yields:
\begin{equation}
\eta_R=c_R+(1-c_R)\rho(s_R),
\qquad
\zeta_R=1,
\qquad
\Psi_R=\eta_R .
\end{equation}
If $2R\le r<R^\gamma$, then $s_R\ge1$ and $0\le t_R<1$, and hence
\begin{equation}
\rho(s_R)=0,
\qquad
\eta_R=c_R,
\qquad
\zeta_R=\rho(t_R),
\qquad
\Psi_R=c_R\zeta_R .
\end{equation}
Finally, if $r\ge R^\gamma$, then $t_R\ge1$; consequently, this yields:
\begin{equation}
\zeta_R=\rho(t_R)=0,
\qquad
\Psi_R=\eta_R\zeta_R=0 .
\end{equation}
These formulas also show that $\Psi_R$ is continuous across $r=R$, $r=2R$, and $r=R^\gamma$: the respective one-sided values are $1$, $c_R$, and $0$. Compact support follows from
\begin{equation}
\Psi_R(x)\ne0
\quad\Longrightarrow\quad r(x)<R^\gamma,
\end{equation}
and Lipschitz regularity follows because $r$ is $1$-Lipschitz and each smooth profile is composed with an affine function of $r$.

To compute each derivative explicitly, set
\[
s_R=\frac{r-R}{R},
\qquad
t_R=\frac{r-2R}{R^\gamma-2R}.
\]
The chain rule and $|\nabla r|=1$ almost everywhere yield
\begin{equation}\label{ch12:equation:positive_tail_eta_gradient}
\nabla\eta_R
=(1-c_R)R^{-1}\rho'(s_R)\nabla r,
\qquad
|\nabla\eta_R|^2
=(1-c_R)^2R^{-2}\rho'(s_R)^2|\nabla r|^2
\le C_\rho^2R^{-2},
\end{equation}
because $0<c_R<1$ and hence $0<1-c_R<1$. The outer profile satisfies the analogous chain rule:
\begin{equation}\label{ch12:equation:positive_tail_zeta_gradient}
\nabla\zeta_R
=(R^\gamma-2R)^{-1}\rho'(t_R)\nabla r,
\qquad
|\nabla\zeta_R|^2
\le C_\rho^2(R^\gamma-2R)^{-2}.
\end{equation}
The first derivative can be nonzero only for $R<r<2R$, while the second can be nonzero only for $2R<r<R^\gamma$. These open annuli are disjoint; consequently, this yields:
\[
\langle\nabla\eta_R,\nabla\zeta_R\rangle
=(1-c_R)R^{-1}(R^\gamma-2R)^{-1}
\rho'(s_R)\rho'(t_R)|\nabla r|^2=0
\]
almost everywhere. Expanding the square and using this identity yields
\[
\begin{aligned}
|\nabla\Psi_R|^2
&=\zeta_R^2|\nabla\eta_R|^2
+2\eta_R\zeta_R\langle\nabla\eta_R,\nabla\zeta_R\rangle
+\eta_R^2|\nabla\zeta_R|^2\\
&=\zeta_R^2|\nabla\eta_R|^2+\eta_R^2|\nabla\zeta_R|^2 .
\end{aligned}
\]
Multiplication by $w_\delta|du|^2$ and integration therefore prove the exact decomposition $J_{1,R}+J_{2,R}$.

On the inner transition annulus $R<r<2R$, one has $\zeta_R=1$. Thus \eqref{ch12:equation:positive_tail_eta_gradient}, nonnegativity of the integrand, and enlargement to the closed annulus give
\[
\begin{aligned}
J_{1,R}
&=\int_{\{R<r<2R\}}|\nabla\eta_R|^2w_\delta|du|^2dV\\
&\le C_\rho^2R^{-2}
\int_{\{R<r<2R\}}w_\delta|du|^2dV\\
&\le C_\rho^2R^{-2}
\int_{B_{2R}\setminus B_R}w_\delta|du|^2dV ,
\end{aligned}
\]
which is \eqref{ch12:equation:positive_tail_J1_bound}.

On the outer transition annulus $2R<r<R^\gamma$, the inner cutoff is exactly the constant $\eta_R=c_R$. Therefore
\[
\Psi_R=c_R\zeta_R,
\qquad
\nabla\Psi_R=c_R\nabla\zeta_R,
\qquad
|\nabla\Psi_R|^2=c_R^2|\nabla\zeta_R|^2 .
\]
Moreover, $\eta_R=c_R$ wherever $\nabla\zeta_R\ne0$; consequently, this yields:
\[
J_{2,R}=c_R^2
\int_{\{2R<r<R^\gamma\}}|\nabla\zeta_R|^2w_\delta|du|^2dV .
\]
Using \eqref{ch12:equation:positive_tail_zeta_gradient} and $c_R^2=R^{-2\gamma}$ yields
\[
\begin{aligned}
J_{2,R}
&\le c_R^2C_\rho^2(R^\gamma-2R)^{-2}
\int_{\{2R<r<R^\gamma\}}w_\delta|du|^2dV\\
&\le C_\rho^2R^{-2\gamma}(R^\gamma-2R)^{-2}
\int_{B_{R^\gamma}\setminus B_{2R}}w_\delta|du|^2dV ,
\end{aligned}
\]
which proves \eqref{ch12:equation:positive_tail_J2_bound}. If $R^\gamma\ge4R$, then $2R\le R^\gamma/2$ and $R^\gamma-2R\ge R^\gamma/2$. Consequently,
\[
R^{-2\gamma}(R^\gamma-2R)^{-2}
\le4R^{-2\gamma}R^{-2\gamma}=4R^{-4\gamma},
\]
giving the simplified outer bound. No lower bound on $|\rho'|$ has been assumed; consequently, a two-sided comparability of the outer gradient with these powers is neither needed nor asserted.

It remains to prove the tail assertions under $W_\delta(u)<+\infty$. Put
\begin{equation}\label{ch12:equation:positive_tail_transition_integrals}
F_\delta:=w_\delta|du|^2\in L^1(M),
\qquad
A_R:=\int_{B_{2R}\setminus B_R}F_\delta\,dV,
\qquad
B_R:=\int_{B_{R^\gamma}\setminus B_{2R}}F_\delta\,dV .
\end{equation}
For each fixed $y\in M$, the corresponding indicators satisfy
\begin{equation}\label{ch12:equation:positive_tail_indicator_limits}
\mathbf 1_{B_{2R}\setminus B_R}(y)\longrightarrow0,
\qquad
\mathbf 1_{B_{R^\gamma}\setminus B_{2R}}(y)\longrightarrow0
\qquad(R\to\infty).
\end{equation}
Indeed, the first indicator vanishes whenever $R\ge r(y)$, and the second vanishes whenever $2R\ge r(y)$. Both integrands are dominated by the fixed integrable function $F_\delta$; consequently, dominated convergence yields
\begin{equation}\label{ch12:equation:positive_tail_AB_vanish}
A_R=\int_M\mathbf 1_{B_{2R}\setminus B_R}F_\delta\,dV\longrightarrow0,
\qquad
B_R=\int_M\mathbf 1_{B_{R^\gamma}\setminus B_{2R}}F_\delta\,dV\longrightarrow0 .
\end{equation}
The inner gradient bound therefore improves to
\begin{equation}\label{ch12:equation:positive_tail_J1_little_o}
0\le J_{1,R}\le C_\rho^2R^{-2}A_R=o(R^{-2}).
\end{equation}
For all sufficiently large $R$, one has $R^\gamma\ge4R$, and the outer estimate takes the form
\begin{equation}\label{ch12:equation:positive_tail_J2_little_o}
0\le J_{2,R}\le4C_\rho^2R^{-4\gamma}B_R=o(R^{-4\gamma}).
\end{equation}
Adding these two relations yields
\begin{equation}\label{ch12:equation:positive_tail_total_gradient_vanish}
0\le\int_M|\nabla\Psi_R|^2w_\delta|du|^2dV
=J_{1,R}+J_{2,R}
=o(R^{-2})+o(R^{-4\gamma})\longrightarrow0 .
\end{equation}
This argument uses only integrability of $F_\delta$ and the outward motion of the two transition annuli. It does not estimate the derivatives $\partial_r|du|^2$ occurring in $I_{1,R}$ and $I_{2,R}$.

Finally, fix $x\in M$. Whenever $R>r(x)$, one has $r(x)<R<2R<R^\gamma$, and hence $\eta_R(x)=1$ and $\zeta_R(x)=1$. It follows that $\Psi_R(x)=1$ for all such $R$. This proves pointwise convergence to one.
\end{proof}
\begin{remark}
The pointwise convergence $\Psi_R(x)\to1$ is eventual in $R$ for each fixed $x$. No monotonicity of $R\mapsto\Psi_R(x)$ is assumed or needed.
\end{remark}

\subsection{Weighted Spaces and Geometric Comparison}\label{ch12:subsection:weighted_l2_sobolev_hardy_inequality}

The next formulas distinguish the one-dimensional Hardy inequality from the geometric inputs required on a manifold.

\begin{definition}\label{ch12:definition:weighted_l2_sobolev_space_definition}
For $\delta\ge0$, let $w_\delta=(1+r^2)^{-\delta}$. Then
\[
L^2_\delta(M)=\{f\text{ measurable}:\int_Mf^2w_\delta dV<\infty\},
\]
and $H^1_\delta(M)$ consists of $f\in L^2_\delta(M)$ whose distributional gradient also lies in $L^2_\delta(M)$.
\end{definition}

\begin{proposition}\label{ch12:lemma:weighted_hardy_inequality_manifold_version}
Let $R_0>0$ and $\alpha>1$. If $f\in C^1([R_0,\infty))$ vanishes for all sufficiently large $r$, then
\[
\int_{R_0}^\infty f^2r^{\alpha-2}dr
\le\frac4{(\alpha-1)^2}\int_{R_0}^\infty(f')^2r^\alpha dr .
\]
The same estimate holds for $f\in C^1([R_0,\infty))$ with $f(r)\to0$ as $r\to\infty$ whenever the right-hand side is finite. For the manifold version, let $\mathcal E\subset M$ be an exterior domain admitting a normal polar parametrization
\[
\Phi:(R_0,\infty)\times\mathcal S\longrightarrow\mathcal E,
\qquad \Phi^*dV=\theta(r,\sigma)dr\,d\sigma,
\]
where $r\circ\Phi=r$, $|\nabla r|=1$, and the radial parameter direction satisfies
\[
d\Phi_{(r,\sigma)}(\partial_r)=(\nabla r)_{\Phi(r,\sigma)},
\]
and there are $c_*,C_*>0$ such that
\[
c_*r^{m-1}\le\theta(r,\sigma)\le C_*r^{m-1}
\qquad((r,\sigma)\in(R_0,\infty)\times\mathcal S).
\]
If $m-2\delta-2>0$, then every $\psi\in C_c^1(\mathcal E)$ satisfies
\[
\int_{\mathcal E}\psi^2r^{-2\delta-2}dV
\le\frac{4C_*}{c_*(m-2\delta-2)^2}
\int_{\mathcal E}|\nabla\psi|^2r^{-2\delta}dV .
\]
\end{proposition}
\begin{proof}
Set
\begin{equation}
L_S:=\int_{R_0}^Sf^2r^{\alpha-2}dr,
\qquad
D_S:=\int_{R_0}^S(f')^2r^\alpha dr,
\qquad
D:=\int_{R_0}^{\infty}(f')^2r^\alpha dr .
\end{equation}
If $D=+\infty$, the stated inequality is automatic; consequently, assume $D<+\infty$. We first verify that $f'$ is absolutely integrable with the required boundary weight. For every $r\ge R_0$, Cauchy--Schwarz yields
\begin{equation}
\begin{aligned}
\int_r^\infty|f'(s)|ds
&=\int_r^\infty |f'(s)|s^{\alpha/2}s^{-\alpha/2}ds\\
&\le\left(\int_r^\infty(f'(s))^2s^\alpha ds\right)^{1/2}
\left(\int_r^\infty s^{-\alpha}ds\right)^{1/2}\\
&=\frac{r^{(1-\alpha)/2}}{\sqrt{\alpha-1}}
\left(\int_r^\infty(f'(s))^2s^\alpha ds\right)^{1/2}<+\infty .
\end{aligned}
\end{equation}
Thus $f(r)=-\int_r^\infty f'(s)ds$ is absolutely convergent, and
\begin{equation}
|f(r)|\le\frac{r^{(1-\alpha)/2}}{\sqrt{\alpha-1}}
\left(\int_r^\infty(f'(s))^2s^\alpha ds\right)^{1/2}.
\end{equation}
Squaring and multiplying by $r^{\alpha-1}$ yield the boundary estimate
\begin{equation}\label{ch12:equation:hardy_boundary_vanishes}
0\le f(r)^2r^{\alpha-1}
\le\frac1{\alpha-1}\int_r^\infty(f'(s))^2s^\alpha ds
\longrightarrow0
\qquad(r\to\infty),
\end{equation}
because the tail of the finite integral $D$ tends to zero.

On the finite interval $[R_0,S]$, the product rule yields
\begin{equation}
\frac{d}{dr}\left(f(r)^2r^{\alpha-1}\right)
=2f(r)f'(r)r^{\alpha-1}
+(\alpha-1)f(r)^2r^{\alpha-2}.
\end{equation}
Integration therefore produces the exact identity
\begin{equation}\label{ch12:equation:hardy_finite_interval_identity}
(\alpha-1)L_S+2\int_{R_0}^Sff'r^{\alpha-1}dr
=f(S)^2S^{\alpha-1}-f(R_0)^2R_0^{\alpha-1}.
\end{equation}
Moreover, we have:
\begin{equation}\label{ch12:equation:hardy_cross_cauchy_schwarz}
\begin{aligned}
2\left|\int_{R_0}^Sff'r^{\alpha-1}dr\right|
&=2\left|\int_{R_0}^S(fr^{(\alpha-2)/2})(f'r^{\alpha/2})dr\right|\\
&\le2L_S^{1/2}D_S^{1/2}
\le2L_S^{1/2}D^{1/2}.
\end{aligned}
\end{equation}
Dropping the nonpositive term $-f(R_0)^2R_0^{\alpha-1}$ from the right-hand side of \eqref{ch12:equation:hardy_finite_interval_identity} and applying \eqref{ch12:equation:hardy_cross_cauchy_schwarz} give
\begin{equation}\label{ch12:equation:hardy_apriori_finiteness_inequality}
(\alpha-1)L_S
\le f(S)^2S^{\alpha-1}+2L_S^{1/2}D^{1/2}.
\end{equation}
This inequality proves that $L_S$ remains bounded. Otherwise there would be $S_j\to\infty$ with $L_{S_j}\to\infty$, and division by $L_{S_j}$ would imply
\begin{equation}
0<\alpha-1
\le\frac{f(S_j)^2S_j^{\alpha-1}}{L_{S_j}}
+\frac{2D^{1/2}}{L_{S_j}^{1/2}}
\longrightarrow0,
\end{equation}
a contradiction. Hence the monotone limit
\begin{equation}
L:=\lim_{S\to\infty}L_S
=\int_{R_0}^{\infty}f^2r^{\alpha-2}dr
\end{equation}
is finite. The cross term is now absolutely integrable because
\begin{equation}
\int_{R_0}^{\infty}|ff'|r^{\alpha-1}dr
\le L^{1/2}D^{1/2}<+\infty .
\end{equation}
Consequently, taking $S\to\infty$ in \eqref{ch12:equation:hardy_finite_interval_identity} and using \eqref{ch12:equation:hardy_boundary_vanishes} give
\begin{equation}
(\alpha-1)L+2\int_{R_0}^{\infty}ff'r^{\alpha-1}dr
=-f(R_0)^2R_0^{\alpha-1}\le0 .
\end{equation}
It follows that
\begin{equation}
(\alpha-1)L
\le2\left|\int_{R_0}^{\infty}ff'r^{\alpha-1}dr\right|
\le2L^{1/2}D^{1/2}.
\end{equation}
If $L=0$, there is nothing to prove. If $L>0$, division by $L^{1/2}$ yields
\begin{equation}
\sqrt L\le\frac2{\alpha-1}\sqrt D,
\qquad
L\le\frac4{(\alpha-1)^2}D,
\end{equation}
which is exactly the one-dimensional estimate. This argument includes both compactly supported $f$ and the stated extension with $f(r)\to0$ and $D<+\infty$; no finiteness of $L$ has been assumed in advance.

For the manifold conversion, set
\begin{equation}\label{ch12:equation:manifold_hardy_alpha_choice}
\alpha=m-2\delta-1>1,
\qquad
K_\alpha=\frac4{(\alpha-1)^2}
=\frac4{(m-2\delta-2)^2}.
\end{equation}
For each fixed angular variable $\sigma\in\mathcal S$, define
\begin{equation}\label{ch12:equation:manifold_hardy_direction_profile}
f_\sigma(r)=\psi(\Phi(r,\sigma)).
\end{equation}
The normal polar condition identifies the parameter derivative with the Riemannian radial derivative:
\begin{equation}\label{ch12:equation:manifold_hardy_parameter_derivative_identity}
\begin{aligned}
\partial_rf_\sigma(r)
&=d\psi_{\Phi(r,\sigma)}\bigl(d\Phi_{(r,\sigma)}(\partial_r)\bigr)\\
&=d\psi_{\Phi(r,\sigma)}\bigl((\nabla r)_{\Phi(r,\sigma)}\bigr)
=\langle\nabla\psi,\nabla r\rangle_{\Phi(r,\sigma)} .
\end{aligned}
\end{equation}
In particular, no additional radial-speed factor is hidden in the change of variables.
Compactness of $\operatorname{supp}\psi$ in $\mathcal E$ makes $\Phi^{-1}(\operatorname{supp}\psi)$ compact in $(R_0,\infty)\times\mathcal S$. The radial coordinate attains a finite maximum $R_1>R_0$ on this compact set, and hence
\begin{equation}
f_\sigma(r)=\psi(\Phi(r,\sigma))=0
\qquad(r\ge R_1,\ \sigma\in\mathcal S).
\end{equation}
Thus the one-dimensional result applies uniformly in the angular variable. Define
\begin{equation}\label{ch12:equation:manifold_hardy_direction_AD}
\begin{aligned}
A_\sigma&=\int_{R_0}^{\infty}f_\sigma(r)^2r^{m-2\delta-3}dr,\\
D_\sigma&=\int_{R_0}^{\infty}|\partial_rf_\sigma(r)|^2r^{m-2\delta-1}dr .
\end{aligned}
\end{equation}
The one-dimensional estimate with $\alpha=m-2\delta-1$ yields
\begin{equation}\label{ch12:equation:manifold_hardy_direction_estimate}
0\le A_\sigma\le K_\alpha D_\sigma .
\end{equation}
Integration over $\mathcal S$ preserves the inequality:
\begin{equation}\label{ch12:equation:manifold_hardy_angular_integration}
0\le\int_{\mathcal S}A_\sigma d\sigma
\le K_\alpha\int_{\mathcal S}D_\sigma d\sigma .
\end{equation}
The two sides must now be converted with the Jacobian bounds in the correct directions. First, we have:
\begin{equation}\label{ch12:equation:manifold_hardy_left_conversion}
\begin{aligned}
L_\mathcal E
&:=\int_{\mathcal E}\psi^2r^{-2\delta-2}dV\\
&=\int_{\mathcal S}\int_{R_0}^{\infty}
f_\sigma(r)^2r^{-2\delta-2}\theta(r,\sigma)dr\,d\sigma\\
&\le C_*\int_{\mathcal S}\int_{R_0}^{\infty}
f_\sigma(r)^2r^{m-2\delta-3}dr\,d\sigma
=C_*\int_{\mathcal S}A_\sigma d\sigma .
\end{aligned}
\end{equation}
Second, the lower Jacobian bound is the one needed on the derivative side:
\begin{equation}\label{ch12:equation:manifold_hardy_radial_derivative_conversion}
\begin{aligned}
D_{\mathcal E,\mathrm{rad}}
&:=\int_{\mathcal E}|\langle\nabla\psi,\nabla r\rangle|^2r^{-2\delta}dV\\
&=\int_{\mathcal S}\int_{R_0}^{\infty}
|\partial_rf_\sigma(r)|^2r^{-2\delta}\theta(r,\sigma)dr\,d\sigma\\
&\ge c_*\int_{\mathcal S}\int_{R_0}^{\infty}
|\partial_rf_\sigma(r)|^2r^{m-2\delta-1}dr\,d\sigma
=c_*\int_{\mathcal S}D_\sigma d\sigma .
\end{aligned}
\end{equation}
Combining \eqref{ch12:equation:manifold_hardy_angular_integration}--\eqref{ch12:equation:manifold_hardy_radial_derivative_conversion} yields
\begin{equation}\label{ch12:equation:manifold_hardy_before_gradient}
L_\mathcal E
\le C_*K_\alpha\int_{\mathcal S}D_\sigma d\sigma
\le\frac{C_*K_\alpha}{c_*}D_{\mathcal E,\mathrm{rad}} .
\end{equation}
Finally, equation~\eqref{ch12:equation:manifold_hardy_parameter_derivative_identity}, $|\nabla r|=1$, and Cauchy--Schwarz yield
\begin{equation}\label{ch12:equation:manifold_hardy_radial_full_gradient}
|\partial_rf_\sigma(r)|^2
=|\langle\nabla\psi,\nabla r\rangle|^2
\le|\nabla\psi|^2|\nabla r|^2
=|\nabla\psi|^2
\end{equation}
at $\Phi(r,\sigma)$, and therefore
\begin{equation}\label{ch12:equation:manifold_hardy_final_constant}
L_\mathcal E
\le\frac{4C_*}{c_*(m-2\delta-2)^2}
\int_{\mathcal E}|\nabla\psi|^2r^{-2\delta}dV .
\end{equation}
All integrals are finite because $\psi$ has compact support in the smooth exterior domain. The upper Jacobian bound controls the left-hand side, whereas the lower bound controls the return from the Euclidean radial derivative integral to the manifold derivative integral; the two bounds play different roles and cannot be replaced by Bishop--Gromov alone.
\end{proof}
\begin{remark}
Nonnegative Ricci curvature yields the upper Jacobian estimate used for volume comparison. The two-sided Jacobian hypothesis of Proposition~\ref{ch12:lemma:weighted_hardy_inequality_manifold_version} is an independent geometric assumption and is therefore stated explicitly.
\end{remark}

We use the following form of the result in \cite[Theorem~5.3]{ch12:BallmannRiccatiNotes}.
\begin{theorem}\label{ch12:lemma:bishop_gromov_volume_upper_bound_lemma}
On a complete Riemannian manifold without boundary, if $\operatorname{Ric}_M\ge0$, then $\operatorname{Vol}B_R(o)\le\omega_mR^m$ and $R^{-m}\operatorname{Vol}B_R(o)$ is nonincreasing.
\end{theorem}

\begin{corollary}\label{ch12:corollary:volume_scaling_estimate_corollary}
Let $(M^m,g)$ be a complete Riemannian manifold without boundary and with $\operatorname{Ric}_M\ge0$. For every $R>0$ and $\gamma\in\mathbb R$ with $R^\gamma>2R$, the following holds:
\[
\operatorname{Vol}(B_{2R}\setminus B_R)\le2^m\omega_mR^m,
\qquad
\operatorname{Vol}B_{R^\gamma}\le\omega_mR^{m\gamma}.
\]
\end{corollary}
\begin{proof}
The set inclusion $B_{2R}\setminus B_R\subset B_{2R}$ and Bishop--Gromov comparison \cite[Theorem~5.3]{ch12:BallmannRiccatiNotes} give
\begin{equation}
\operatorname{Vol}(B_{2R}\setminus B_R)
\le\operatorname{Vol}B_{2R}
\le\omega_m(2R)^m
=2^m\omega_mR^m .
\end{equation}
For the second estimate, the radius $R^\gamma$ is positive; consequently, the same comparison lemma yields
\begin{equation}
\operatorname{Vol}B_{R^\gamma}
\le\omega_m(R^\gamma)^m
=\omega_mR^{m\gamma}.
\end{equation}
These are the two asserted upper bounds; the exponent $\gamma$ appears only through $(R^\gamma)^m=R^{m\gamma}$.
\end{proof}
\begin{remark}
Corollary~\ref{ch12:corollary:volume_scaling_estimate_corollary} yields only upper volume bounds. The lower volume growth in the main theorem is an independent hypothesis.
\end{remark}

\section{Integral Splitting and Parameter Analysis}\label{ch12:section:core_theorem_system}

\begin{definition}\label{ch12:definition:exponential_balance_functional_definition}
For $\gamma>3$ and a perturbation parameter $\varepsilon$, retain the algebraic expression
\[
E(\gamma,\varepsilon,m)=\gamma(m-6)+1-2\varepsilon .
\]
It records candidate powers only; its geometric use requires an independently proved energy bound.
\end{definition}

\begin{proposition}\label{ch12:proposition:integral_split_identity_double_cutoff}
Let $u$ be smooth harmonic and let $\Psi_R$ be the positive-tail cutoff. Then
\begin{equation}\label{ch12:equation:lem5_main_integral_identity}
\begin{aligned}
&\int_M\Psi_R^2\left(|\nabla du|^2-\frac12\Delta|du|^2\right)dV\\
&\quad=\int_M\Psi_R^2|\nabla du|^2dV
+\int_M\Psi_R\langle\nabla\Psi_R,\nabla|du|^2\rangle dV\\
&\quad=\int_M\Psi_R^2|\nabla du|^2dV+I_{1,R}+I_{2,R},
\end{aligned}
\end{equation}
where
\[
I_{1,R}=\int_M\Psi_R\zeta_R\langle\nabla\eta_R,\nabla|du|^2\rangle dV,
\qquad
I_{2,R}=\int_M\Psi_R\eta_R\langle\nabla\zeta_R,\nabla|du|^2\rangle dV .
\]
\end{proposition}
\begin{proof}
Write $F=|du|^2$ and $\Psi=\Psi_R$. Since $u$ is smooth, $F$ is smooth; since $\Psi$ is compactly supported and Lipschitz, all the integrals below are finite and $\nabla\Psi$ exists almost everywhere. The square of $\Psi$ is also compactly supported and Lipschitz, with
\begin{equation}\label{ch12:equation:splitting_gradient_square_cutoff}
\nabla(\Psi^2)=2\Psi\nabla\Psi
\qquad\text{almost everywhere}.
\end{equation}
To justify integration by parts for a Lipschitz cutoff, choose a relatively compact smooth domain $\Omega$ such that $\operatorname{supp}\Psi\Subset\Omega$. Compactly supported mollification in coordinate charts yields $\Psi_j\in C_c^\infty(\Omega)$ satisfying
\begin{equation}
\Psi_j\longrightarrow\Psi
\quad\text{uniformly on }\Omega,
\qquad
\nabla\Psi_j\longrightarrow\nabla\Psi
\quad\text{in }L^2(\Omega;TM),
\end{equation}
with $\|\nabla\Psi_j\|_{L^2(\Omega)}$ bounded. For each $j$, the vector field $\Psi_j^2\nabla F$ is smooth and compactly supported inside $\Omega$. The divergence theorem therefore yields, without any boundary term, the following:
\begin{equation}\label{ch12:equation:splitting_divergence_theorem}
0=\int_{\partial\Omega}\Psi_j^2\langle\nabla F,\nu\rangle dS
=\int_\Omega\operatorname{div}(\Psi_j^2\nabla F)dV .
\end{equation}
The smooth product rule yields
\begin{equation}\label{ch12:equation:splitting_divergence_expanded}
\operatorname{div}(\Psi_j^2\nabla F)
=2\Psi_j\langle\nabla\Psi_j,\nabla F\rangle+\Psi_j^2\Delta F .
\end{equation}
It remains to pass to the limit in each term. Since $F$ is smooth on $\overline\Omega$ and $\Psi_j\to\Psi$ uniformly, the following holds:
\begin{equation}
\left|\int_\Omega(\Psi_j^2-\Psi^2)\Delta FdV\right|
\le\|\Psi_j^2-\Psi^2\|_{L^\infty(\Omega)}
\sup_{\overline\Omega}|\Delta F|\operatorname{Vol}(\Omega)
\longrightarrow0 .
\end{equation}
For the gradient term, write
\begin{equation}
\begin{aligned}
&\Psi_j\langle\nabla\Psi_j,\nabla F\rangle
-\Psi\langle\nabla\Psi,\nabla F\rangle\\
&\quad=(\Psi_j-\Psi)\langle\nabla\Psi_j,\nabla F\rangle
+\Psi\langle\nabla\Psi_j-\nabla\Psi,\nabla F\rangle .
\end{aligned}
\end{equation}
Cauchy--Schwarz and boundedness of $\Psi$ and $\nabla F$ on $\overline\Omega$ give
\begin{equation}
\begin{aligned}
&\left|\int_\Omega\left(\Psi_j\langle\nabla\Psi_j,\nabla F\rangle
-\Psi\langle\nabla\Psi,\nabla F\rangle\right)dV\right|\\
&\quad\le C_F\|\Psi_j-\Psi\|_{L^\infty(\Omega)}
\|\nabla\Psi_j\|_{L^2(\Omega)}
+C_F\|\Psi\|_{L^\infty(\Omega)}
\|\nabla\Psi_j-\nabla\Psi\|_{L^2(\Omega)},
\end{aligned}
\end{equation}
which tends to zero. Taking the limit in \eqref{ch12:equation:splitting_divergence_theorem}--\eqref{ch12:equation:splitting_divergence_expanded} and extending the integrals by zero to $M$ consequently yields the Lipschitz identity
\begin{equation}\label{ch12:equation:splitting_ibp_raw}
\begin{aligned}
0&=2\int_M\Psi\langle\nabla\Psi,\nabla F\rangle dV
+\int_M\Psi^2\Delta FdV,\\
\int_M\Psi^2\Delta FdV
&=-2\int_M\Psi\langle\nabla\Psi,\nabla F\rangle dV .
\end{aligned}
\end{equation}
After division by $2$ and substitution of $F=|du|^2$, this becomes
\begin{equation}\label{ch12:equation:splitting_half_laplacian}
\frac12\int_M\Psi^2\Delta|du|^2dV
=-\int_M\Psi\langle\nabla\Psi,\nabla|du|^2\rangle dV .
\end{equation}
Subtracting \eqref{ch12:equation:splitting_half_laplacian} from the finite integral $\int_M\Psi^2|\nabla du|^2dV$ therefore yields
\begin{equation}\label{ch12:equation:splitting_first_equality_expanded}
\begin{aligned}
&\int_M\Psi^2\left(|\nabla du|^2-\frac12\Delta|du|^2\right)dV\\
&\quad=\int_M\Psi^2|\nabla du|^2dV
-\frac12\int_M\Psi^2\Delta|du|^2dV\\
&\quad=\int_M\Psi^2|\nabla du|^2dV
+\int_M\Psi\langle\nabla\Psi,\nabla|du|^2\rangle dV .
\end{aligned}
\end{equation}
The second-derivative integral remains on the right-hand side; it is not cancelled by the integration by parts.
The product rule for the two Lipschitz factors in $\Psi=\eta_R\zeta_R$ yields
\begin{equation}\label{ch12:equation:splitting_product_rule_explicit}
\nabla\Psi=\zeta_R\nabla\eta_R+\eta_R\nabla\zeta_R .
\end{equation}
Inserting this sum into the inner product and using bilinearity produce
\begin{equation}\label{ch12:equation:splitting_inner_product_expanded}
\begin{aligned}
\Psi\langle\nabla\Psi,\nabla|du|^2\rangle
={}&\Psi\zeta_R\langle\nabla\eta_R,\nabla|du|^2\rangle\\
&+\Psi\eta_R\langle\nabla\zeta_R,\nabla|du|^2\rangle .
\end{aligned}
\end{equation}
The two summands can also be written entirely in radial form. Put $F=|du|^2$ and $\partial_rF=\langle\nabla r,\nabla F\rangle$. The explicit cutoff gradients give
\begin{equation}\label{ch12:equation:splitting_I1_radial_exact}
\begin{aligned}
I_{1,R}
&=\frac{1-c_R}{R}\int_{\{R<r<2R\}}
\Psi_R\zeta_R\rho'(s_R)\partial_rF\,dV\\
&=\frac{1-c_R}{R}\int_{\{R<r<2R\}}
\eta_R\rho'(s_R)\partial_rF\,dV ,
\end{aligned}
\end{equation}
because $\zeta_R=1$ and $\Psi_R=\eta_R$ on the inner transition annulus. On the outer transition annulus, the exact relations $\eta_R=c_R$ and $\Psi_R=c_R\zeta_R$ yield
\begin{equation}\label{ch12:equation:splitting_I2_radial_exact}
\begin{aligned}
I_{2,R}
&=\frac1{R^\gamma-2R}\int_{\{2R<r<R^\gamma\}}
\Psi_R\eta_R\rho'(t_R)\partial_rF\,dV\\
&=\frac{c_R^2}{R^\gamma-2R}\int_{\{2R<r<R^\gamma\}}
\zeta_R\rho'(t_R)\partial_rF\,dV .
\end{aligned}
\end{equation}
These displays prove directly that the two remainders have disjoint radial supports:
\begin{equation}
\operatorname{supp}(\eta_R\rho'(s_R))\subset\overline B_{2R}\setminus B_R,
\qquad
\operatorname{supp}(\zeta_R\rho'(t_R))\subset\overline B_{R^\gamma}\setminus B_{2R}.
\end{equation}
They also explain why no sign can be assigned from the cutoff alone. Although
\begin{equation}
1-c_R>0,
\qquad c_R^2>0,
\qquad \rho'(s_R)\le0,
\qquad \rho'(t_R)\le0,
\end{equation}
the factor $\partial_rF=2\sum_i\langle(\nabla_{\nabla r}du)(e_i),du(e_i)\rangle$ need not have a fixed sign. The pointwise estimates obtained by taking absolute values are consequently
\begin{equation}
|I_{1,R}|
\le\frac{(1-c_R)C_\rho}{R}
\int_{\{R<r<2R\}}\eta_R|\partial_rF|dV
\end{equation}
and
\begin{equation}
|I_{2,R}|
\le\frac{c_R^2C_\rho}{R^\gamma-2R}
\int_{\{2R<r<R^\gamma\}}\zeta_R|\partial_rF|dV .
\end{equation}
Any further decay assertion must therefore come from independently proved control of $\partial_rF$ or from a signed cancellation, not from the formal powers $R^{-1}$ and $(R^\gamma-2R)^{-1}$ alone.

Both terms are integrable: each cutoff and each cutoff gradient is bounded on its compact support, and $\nabla|du|^2$ is continuous there. Integration of \eqref{ch12:equation:splitting_inner_product_expanded} yields
\begin{equation}\label{ch12:equation:splitting_two_integrals_expanded}
\begin{aligned}
&\int_M\Psi\langle\nabla\Psi,\nabla|du|^2\rangle dV\\
&\quad=\int_M\Psi\zeta_R\langle\nabla\eta_R,\nabla|du|^2\rangle dV
+\int_M\Psi\eta_R\langle\nabla\zeta_R,\nabla|du|^2\rangle dV .
\end{aligned}
\end{equation}
With the definitions of $I_{1,R}$ and $I_{2,R}$ in the statement, the right-hand side is exactly
\begin{equation}\label{ch12:equation:splitting_I_sum_expanded}
\int_M\Psi\zeta_R\langle\nabla\eta_R,\nabla|du|^2\rangle dV
+\int_M\Psi\eta_R\langle\nabla\zeta_R,\nabla|du|^2\rangle dV
=I_{1,R}+I_{2,R}.
\end{equation}
Combining \eqref{ch12:equation:splitting_first_equality_expanded}--\eqref{ch12:equation:splitting_I_sum_expanded} proves the claimed identity. The argument uses only compactly supported integration by parts and the product rule; it does not assume that either remainder has a sign or tends to zero as $R\to\infty$.
\end{proof}
\begin{remark}
The two remainder terms require separate estimates, and the second-derivative integral remains on the right-hand side rather than being cancelled by the cutoff identity. Equations~\eqref{ch12:equation:splitting_I1_radial_exact} and~\eqref{ch12:equation:splitting_I2_radial_exact} show that the identity alone yields neither a fixed sign nor decay of either term.
\end{remark}

\label{ch12:subsection:supercritical_cylinder_verification}

\begin{proof}[Proof of Theorem~\ref{ch12:theorem:high_dim_nonconstant_stable_harmonic_map_counterexample}]
The product metric on $M=\mathbb R\times\mathbb S^{m-1}$ is complete because both factors are complete. In product coordinates $(t,\theta)$, its Ricci tensor satisfies
\begin{equation}\label{ch12:equation:cylinder_metric_ricci}
g_M=dt^2+g_{\mathbb S^{m-1}},
\qquad
\operatorname{Ric}_M=\operatorname{Ric}_{\mathbb S^{m-1}}
=(m-2)g_{\mathbb S^{m-1}}\ge0 .
\end{equation}
Let $\partial_t$ denote the unit vector field in the real factor and let $X,Y$ be arbitrary vector fields tangent to $\mathbb S^{m-1}$. The product connection satisfies
\begin{equation}
\nabla^M_{\partial_t}\partial_t=0,
\qquad
\nabla^M_{\partial_t}X=\nabla^M_X\partial_t=0,
\qquad
\nabla^M_XY=\nabla^{\mathbb S^{m-1}}_XY .
\end{equation}
Since $t$ depends only on the real coordinate, one has:
\begin{equation}
dt(\partial_t)=1,
\qquad dt(X)=0,
\qquad |dt|_{g_M}^2=1 .
\end{equation}
Its Hessian can be checked in all three configurations:
\begin{equation}
\nabla^2t(\partial_t,\partial_t)
=\partial_t(\partial_tt)-(\nabla^M_{\partial_t}\partial_t)t=0,
\end{equation}
\begin{equation}
\nabla^2t(\partial_t,X)
=\partial_t(Xt)-(\nabla^M_{\partial_t}X)t=0,
\qquad
\nabla^2t(X,\partial_t)=0,
\end{equation}
and
\begin{equation}
\nabla^2t(X,Y)
=X(Yt)-(\nabla^M_XY)t
=-dt(\nabla^{\mathbb S^{m-1}}_XY)=0 .
\end{equation}
By bilinearity this proves
\begin{equation}\label{ch12:equation:cylinder_t_hessian}
\nabla^2t=0,
\qquad
\Delta_Mt=\operatorname{tr}_{g_M}\nabla^2t=0 .
\end{equation}
Let $\gamma:\mathbb R\to\mathbb S^1$ be the unit-speed geodesic $\gamma(t)=[t]$. Its geodesic equation and the composition formula for the tension field give
\begin{equation}\label{ch12:equation:cylinder_gamma_geodesic}
|\gamma'|=1,\qquad \nabla^{N}_{t}\gamma'=0,
\end{equation}
and hence
\begin{equation}\label{ch12:equation:cylinder_composition_tension}
\tau(u)=d\gamma(\tau(t))+\operatorname{tr}_{g_M}(\nabla d\gamma)(dt,dt)=0 .
\end{equation}
Thus $u=\gamma\circ t$ is harmonic. It is nonconstant because, for example, $\gamma(0)$ and $\gamma(\pi)$ are antipodal points of $\mathbb S^1$. If $e_0=\partial_t$ and $e_1,\ldots,e_{m-1}$ form a local orthonormal frame on the spherical factor, then
\begin{equation}
du(e_0)=\gamma'(t),
\qquad du(e_a)=0\quad(1\le a\le m-1),
\end{equation}
and therefore
\begin{equation}\label{ch12:equation:cylinder_energy_density}
du=\gamma'(t)\,dt,
\qquad |du|^2=\sum_{j=0}^{m-1}|du(e_j)|^2
=|\gamma'|^2=1 .
\end{equation}
The target $\mathbb S^1$ is one-dimensional; consequently, its Riemannian curvature tensor vanishes identically. Moreover, the unit section $E(t,\theta):=\gamma'(t)$ trivializes $u^*T\mathbb S^1$ and is parallel for the pullback connection: if $X$ is tangent to the spherical factor then $du(X)=0$, while
\begin{equation}
\nabla^{u^*TN}_{\partial_t}E
=\nabla^N_{\gamma'(t)}\gamma'=0,
\qquad
\nabla^{u^*TN}_XE=0 .
\end{equation}
Every compactly supported smooth section can therefore be written uniquely as $V=fE$ with $f\in C_c^\infty(M)$, and
\begin{equation}
\nabla^{u^*TN}V=df\otimes E,
\qquad
|\nabla^{u^*TN}V|^2=|df|_{g_M}^2 .
\end{equation}
The second variation consequently reduces to
\begin{equation}\label{ch12:equation:cylinder_stability_form}
\begin{aligned}
Q_u(V,V)
&=\int_M\left(|\nabla V|^2-
\sum_i\langle R^N(V,du(e_i))du(e_i),V\rangle\right)dV\\
&=\int_M|df|^2dV\ge0 .
\end{aligned}
\end{equation}
Thus $u$ is stable in the standard vector-section sense. This computation uses both the flatness of $\mathbb S^1$ and the parallel trivialization; it does not identify vector-section stability with the separately defined scalar Bochner-stable class. No conical singularities, desingularization, or dimensional threshold are needed.

We compute the exterior weighted tail directly, without relying on the total energy. Put $o=(0,\theta_0)$ and let $D=\operatorname{diam}(\mathbb S^{m-1})$. The product distance satisfies
\begin{equation}\label{ch12:equation:cylinder_distance_two_sided}
|t|\le r(t,\theta):=d_M(o,(t,\theta))\le |t|+D .
\end{equation}
To verify the lower distance bound, let $\pi_{\mathbb R}(t,\theta)=t$ be projection onto the real factor. It decreases lengths; consequently, every admissible curve $\beta$ from $o$ to $(t,\theta)$ satisfies
\begin{equation}
\operatorname{Length}(\pi_{\mathbb R}\circ\beta)
\le\operatorname{Length}(\beta),
\end{equation}
and the projected curve joins $0$ to $t$. Taking the infimum over $\beta$ yields
\begin{equation}
|t|=d_{\mathbb R}(0,t)\le d_M(o,(t,\theta))=r(t,\theta).
\end{equation}
For the upper bound, compactness of $\mathbb S^{m-1}$ supplies a minimizing unit-speed spherical geodesic $\eta:[0,\ell]\to\mathbb S^{m-1}$ from $\theta_0$ to $\theta$, with $\ell=d_{\mathbb S^{m-1}}(\theta_0,\theta)\le D$. The curve
\begin{equation}
\beta_1(s)=(0,\eta(s)),
\qquad 0\le s\le\ell,
\end{equation}
has length $\ell$, and the curve
\begin{equation}
\beta_2(s)=(st,\theta),
\qquad 0\le s\le1,
\end{equation}
starts at $(0,\theta)$, ends at $(t,\theta)$, and has length $|t|$. Concatenating $\beta_1$ and $\beta_2$ yields an admissible piecewise smooth curve from $o$ to $(t,\theta)$; consequently, this yields:
\begin{equation}
r(t,\theta)
\le\operatorname{Length}(\beta_1)+\operatorname{Length}(\beta_2)
=\ell+|t|\le D+|t|.
\end{equation}
These are precisely the two inequalities in \eqref{ch12:equation:cylinder_distance_two_sided}; no unidentified comparison-geometry constant enters them.

The inclusion $\{|t|<R\}\times\mathbb S^{m-1}\supset B_R(o)$ follows from the lower bound in \eqref{ch12:equation:cylinder_distance_two_sided}: $r(t,\theta)<R$ forces $|t|<R$. Conversely, if $R>D$ and $|t|<R-D$, then the upper bound in \eqref{ch12:equation:cylinder_distance_two_sided} yields
\begin{equation}
r(t,\theta)\le |t|+D<(R-D)+D=R
\end{equation}
for every $\theta$. Consequently,
\begin{equation}
(-R+D,R-D)\times\mathbb S^{m-1}
\subset B_R(o)
\subset(-R,R)\times\mathbb S^{m-1}
\qquad(R>D).
\end{equation}
The Riemannian volume form of the product metric is $dt\,d\theta$; consequently, integration of these two inclusions yields
\begin{equation}
2(R-D)|\mathbb S^{m-1}|
\le\operatorname{Vol}B_R(o)
\le2R|\mathbb S^{m-1}|.
\end{equation}
In particular, for $R\ge2D$ we have $R-D\ge R/2$, and hence
\begin{equation}
\operatorname{Vol}B_R(o)
\ge R|\mathbb S^{m-1}|.
\end{equation}
Thus the volume lower bound in the main theorem holds with the explicit choices
\begin{equation}
q=1,
\qquad \nu=|\mathbb S^{m-1}|,
\qquad R_1=\max\{1,2D\}.
\end{equation}
Moreover, dividing the two-sided volume estimate by $R$ yields
\begin{equation}
2\left(1-\frac DR\right)|\mathbb S^{m-1}|
\le\frac{\operatorname{Vol}B_R(o)}R
\le2|\mathbb S^{m-1}|,
\qquad
\lim_{R\to\infty}\frac{\operatorname{Vol}B_R(o)}R
=2|\mathbb S^{m-1}|.
\end{equation}
Consequently, $\operatorname{Vol}B_R(o)\asymp R$ with completely explicit constants.

Since $u=[t]$ is unit speed, $|du|^2=1$. Equation~\eqref{ch12:equation:cylinder_distance_two_sided} first yields $r\ge|t|$, and hence
\begin{equation}\label{ch12:equation:cylinder_weight_upper_by_t}
W_\delta(u)
=\int_M(1+r^2)^{-\delta}dV
\le|\mathbb S^{m-1}|\int_{\mathbb R}(1+t^2)^{-\delta}dt .
\end{equation}
For $\delta>1/2$, split the real line into $[-1,1]$ and its exterior. On the bounded part the integrand is at most one, while on the exterior it is at most $|t|^{-2\delta}$. Therefore
\begin{equation}\label{ch12:equation:cylinder_real_line_weight_explicit}
\begin{aligned}
\int_{\mathbb R}(1+t^2)^{-\delta}dt
&\le2+2\int_1^{\infty}t^{-2\delta}dt\\
&=2+\frac2{2\delta-1}
=\frac{4\delta}{2\delta-1}<+\infty .
\end{aligned}
\end{equation}
Consequently,
\begin{equation}\label{ch12:equation:cylinder_Wdelta_explicit_upper}
W_\delta(u)\le\frac{4\delta|\mathbb S^{m-1}|}{2\delta-1}<+\infty
\qquad(\delta>1/2).
\end{equation}
For the reverse finiteness dichotomy, $r\le|t|+D$ and $2D|t|\le t^2+D^2$ give
\begin{equation}\label{ch12:equation:cylinder_CD_exact}
\begin{aligned}
1+r^2
&\le1+(|t|+D)^2
\le1+2t^2+2D^2\\
&\le(2+2D^2)(1+t^2)=:C_D(1+t^2).
\end{aligned}
\end{equation}
Thus
\begin{equation}\label{ch12:equation:cylinder_weight_lower_by_t}
W_\delta(u)
\ge C_D^{-\delta}|\mathbb S^{m-1}|
\int_{\mathbb R}(1+t^2)^{-\delta}dt .
\end{equation}
If $\delta=0$, the last integral is infinite by linear growth of the primitive. If $0<\delta<1/2$, then, for $A>1$, the following holds:
\begin{equation}\label{ch12:equation:cylinder_subcritical_divergence}
\begin{aligned}
\int_0^A(1+t^2)^{-\delta}dt
&\ge2^{-\delta}\int_1^A t^{-2\delta}dt\\
&=\frac{2^{-\delta}}{1-2\delta}(A^{1-2\delta}-1)
\longrightarrow+\infty .
\end{aligned}
\end{equation}
At the endpoint $\delta=1/2$, define
\begin{equation}
F(A):=\log\left(A+\sqrt{1+A^2}\right).
\end{equation}
Direct differentiation yields
\begin{equation}
\begin{aligned}
F'(A)
&=\frac{1+A/\sqrt{1+A^2}}{A+\sqrt{1+A^2}}\\
&=\frac{A+\sqrt{1+A^2}}{(A+\sqrt{1+A^2})\sqrt{1+A^2}}
=(1+A^2)^{-1/2}.
\end{aligned}
\end{equation}
Since $F(0)=0$, the fundamental theorem of calculus yields
\begin{equation}\label{ch12:equation:cylinder_critical_arsinh}
\int_0^A(1+t^2)^{-1/2}dt
=F(A)-F(0)
=\operatorname{arsinh}A
=\log\left(A+\sqrt{1+A^2}\right).
\end{equation}
For $A\ge1$, the two elementary inequalities
\begin{equation}
\sqrt{1+A^2}\ge\sqrt{A^2}=A,
\qquad
\sqrt{1+A^2}\le\sqrt{A^2+A^2}=\sqrt2A\le2A
\end{equation}
imply
\begin{equation}
2A\le A+\sqrt{1+A^2}\le3A .
\end{equation}
Because $\log$ is increasing, one has:
\begin{equation}\label{ch12:equation:cylinder_critical_log_asymptotic}
\log(2A)\le\operatorname{arsinh}A\le\log(3A)
\qquad(A\ge1),
\end{equation}
and therefore
\begin{equation}
\log2+\log A
\le\int_0^A(1+t^2)^{-1/2}dt
\le\log3+\log A .
\end{equation}
In particular, the endpoint integral diverges logarithmically and has no positive-power divergence. Combining the upper and lower estimates proves
\begin{equation}\label{ch12:equation:cylinder_weight_dichotomy_rechecked}
W_\delta(u)<+\infty
\quad\Longleftrightarrow\quad
\delta>\frac12 .
\end{equation}
Also, for every $A>0$, the following holds:
\begin{equation}
\int_{[-A,A]\times\mathbb S^{m-1}}|du|^2dV
=\int_{[-A,A]\times\mathbb S^{m-1}}dt\,d\theta
=2A|\mathbb S^{m-1}|.
\end{equation}
Monotone convergence therefore yields
\begin{equation}\label{ch12:equation:cylinder_total_energy_infinite}
\int_M|du|^2dV
=\lim_{A\to\infty}2A|\mathbb S^{m-1}|
=+\infty .
\end{equation}
Finite $W_\delta$ in the supercritical range therefore implies neither finite total energy nor constancy.

It remains to compute the exterior tail at the critical scaling. For $\delta>1/2$ and $t\ge a\ge1$, the elementary bound $1+t^2\le2t^2$ yields
\begin{equation}\label{ch12:equation:cylinder_tail_weight_two_sided}
2^{-\delta}t^{-2\delta}
\le(1+t^2)^{-\delta}
\le t^{-2\delta}.
\end{equation}
Integration over $[a,\infty)$ yields the explicit radial bounds
\begin{equation}\label{ch12:equation:cylinder_radial_tail_two_sided}
\frac{2^{-\delta}}{2\delta-1}a^{1-2\delta}
\le\int_a^\infty(1+t^2)^{-\delta}dt
\le\frac1{2\delta-1}a^{1-2\delta}.
\end{equation}
The main term can be obtained without the lossy factor $2^{-\delta}$. For $s\ge0$, convexity of $s\mapsto(1+s)^{-\delta}$ yields
\begin{equation}
(1+s)^{-\delta}\ge1-\delta s .
\end{equation}
Taking $s=t^{-2}$ yields
\begin{equation}
(1+t^2)^{-\delta}
=t^{-2\delta}(1+t^{-2})^{-\delta}
\ge t^{-2\delta}-\delta t^{-2\delta-2}.
\end{equation}
Together with $(1+t^2)^{-\delta}\le t^{-2\delta}$, integration over $[a,\infty)$ yields
\begin{equation}
\begin{aligned}
0
&\le\int_a^\infty\left(t^{-2\delta}-(1+t^2)^{-\delta}\right)dt\\
&\le\delta\int_a^\infty t^{-2\delta-2}dt
=\frac{\delta}{2\delta+1}a^{-2\delta-1}.
\end{aligned}
\end{equation}
Consequently, the exact real-line tail satisfies
\begin{equation}\label{ch12:equation:cylinder_real_line_tail_expansion}
\begin{aligned}
\int_a^\infty(1+t^2)^{-\delta}dt
&=\int_a^\infty t^{-2\delta}dt
+O(a^{-2\delta-1})\\
&=\frac{a^{1-2\delta}}{2\delta-1}+O(a^{-2\delta-1})
\qquad(a\to\infty).
\end{aligned}
\end{equation}
More explicitly, the error is one-sided in the following sense:
\begin{equation}
\frac{a^{1-2\delta}}{2\delta-1}
-\frac{\delta}{2\delta+1}a^{-2\delta-1}
\le\int_a^\infty(1+t^2)^{-\delta}dt
\le\frac{a^{1-2\delta}}{2\delta-1}.
\end{equation}
This expansion verifies both the exponent $1-2\delta$ and the positive limiting scale used below.

For the upper tail estimate, set
\begin{equation}\label{ch12:equation:cylinder_arho_definition}
a_\rho:=\frac\rho2-D,
\qquad \rho\ge\max\{4,4D\}.
\end{equation}
Then $a_\rho\ge\rho/4\ge1$. If $r(t,\theta)>\rho/2$, equation~\eqref{ch12:equation:cylinder_distance_two_sided} implies $|t|>a_\rho$. Using also $r\ge|t|$ and the upper bound in \eqref{ch12:equation:cylinder_radial_tail_two_sided}, we obtain
\begin{equation}\label{ch12:equation:cylinder_T_upper_precise}
\begin{aligned}
T_\rho
&\le2|\mathbb S^{m-1}|\int_{a_\rho}^{\infty}(1+t^2)^{-\delta}dt\\
&\le\frac{2|\mathbb S^{m-1}|}{2\delta-1}a_\rho^{1-2\delta}
\le\frac{2|\mathbb S^{m-1}|4^{2\delta-1}}{2\delta-1}\rho^{1-2\delta}.
\end{aligned}
\end{equation}
For the lower estimate, take $\rho\ge\max\{1,D\}$. If $|t|>\rho$, then $r\ge|t|>\rho/2$; consequently, this region belongs to the tail domain. Moreover, we have:
\begin{equation}\label{ch12:equation:cylinder_tail_lower_region_weight}
r\le|t|+D\le2|t|,
\qquad
1+r^2\le1+4t^2\le4(1+t^2).
\end{equation}
Restricting the integral to this region and applying both estimates in \eqref{ch12:equation:cylinder_radial_tail_two_sided} give
\begin{equation}\label{ch12:equation:cylinder_T_lower_precise}
\begin{aligned}
T_\rho
&\ge2|\mathbb S^{m-1}|4^{-\delta}
\int_\rho^{\infty}(1+t^2)^{-\delta}dt\\
&\ge\frac{2|\mathbb S^{m-1}|8^{-\delta}}{2\delta-1}\rho^{1-2\delta}.
\end{aligned}
\end{equation}
Define the finite positive constants
\begin{equation}\label{ch12:equation:cylinder_tail_constants}
c_{\delta,m}:=\frac{2|\mathbb S^{m-1}|8^{-\delta}}{2\delta-1},
\qquad
C_{\delta,m}:=\frac{2|\mathbb S^{m-1}|4^{2\delta-1}}{2\delta-1}.
\end{equation}
For all sufficiently large $\rho$, the preceding estimates become
\begin{equation}\label{ch12:equation:cylinder_scaled_tail_two_sided}
0<c_{\delta,m}
\le\rho^{2\delta-1}T_\rho
\le C_{\delta,m}<+\infty .
\end{equation}
The sharper real-line expansion also identifies explicit limiting bounds. Since
\begin{equation}
a_\rho/\rho=\frac12-D/\rho\longrightarrow\frac12,
\qquad
T_\rho\le2|\mathbb S^{m-1}|\int_{a_\rho}^\infty(1+t^2)^{-\delta}dt,
\end{equation}
equation~\eqref{ch12:equation:cylinder_real_line_tail_expansion} yields
\begin{equation}
\limsup_{\rho\to\infty}\rho^{2\delta-1}T_\rho
\le\frac{2|\mathbb S^{m-1}|2^{2\delta-1}}{2\delta-1}.
\end{equation}
On the other hand, the lower regional inclusion and \eqref{ch12:equation:cylinder_tail_lower_region_weight} give
\begin{equation}
T_\rho\ge2|\mathbb S^{m-1}|4^{-\delta}
\int_\rho^\infty(1+t^2)^{-\delta}dt,
\end{equation}
and therefore
\begin{equation}
\liminf_{\rho\to\infty}\rho^{2\delta-1}T_\rho
\ge\frac{2|\mathbb S^{m-1}|4^{-\delta}}{2\delta-1}>0 .
\end{equation}
The preceding coarse bounds already give comparability. A sharper computation identifies the exact limiting constant. For a product manifold, the distance from $o=(0,\theta_0)$ satisfies
\begin{equation}\label{ch12:equation:cylinder_product_distance_exact}
r(t,\theta)^2=t^2+s(\theta)^2,
\qquad s(\theta):=d_{\mathbb S^{m-1}}(\theta_0,\theta).
\end{equation}
Indeed, every curve $\beta(\tau)=(\beta_{\mathbb R}(\tau),\beta_{\mathbb S}(\tau))$ joining the two points obeys the vector Minkowski inequality:
\begin{equation}\label{ch12:equation:cylinder_product_distance_lower}
\operatorname{Length}(\beta)
\ge\left[\left(\int|\beta_{\mathbb R}'|d\tau\right)^2
+\left(\int|\beta_{\mathbb S}'|d\tau\right)^2\right]^{1/2}
\ge\sqrt{t^2+s(\theta)^2}.
\end{equation}
Equality is attained by the constant-speed product of a real segment and a minimizing spherical geodesic, which proves \eqref{ch12:equation:cylinder_product_distance_exact}.

Set $a=\rho/2$ and assume $a>D$. The tail domain is then $t^2+s^2>a^2$; consequently, the exact product distance and evenness in $t$ give
\begin{equation}\label{ch12:equation:cylinder_T_exact_polar_product}
T_\rho
=2\int_{\mathbb S^{m-1}}\int_{\sqrt{a^2-s(\theta)^2}}^\infty
(1+s(\theta)^2+t^2)^{-\delta}dt\,d\theta .
\end{equation}
Fix $\theta$, abbreviate $s=s(\theta)$, and put
\begin{equation}\label{ch12:equation:cylinder_sharp_tail_variables}
t_0(s)=\sqrt{a^2-s^2},
\qquad b_s=\sqrt{1+s^2},
\qquad X_s=\frac{t_0(s)}{b_s}.
\end{equation}
The substitution $t=b_su$ yields
\begin{equation}\label{ch12:equation:cylinder_inner_tail_rescaled}
\int_{t_0(s)}^\infty(1+s^2+t^2)^{-\delta}dt
=b_s^{1-2\delta}\int_{X_s}^{\infty}(1+u^2)^{-\delta}du .
\end{equation}
Because $0\le s\le D$, the quantities $b_s$ are uniformly bounded and $X_s\asymp a$. Applying the one-sided expansion \eqref{ch12:equation:cylinder_real_line_tail_expansion} therefore yields
\begin{equation}\label{ch12:equation:cylinder_inner_tail_uniform_expansion}
\begin{aligned}
&b_s^{1-2\delta}\int_{X_s}^{\infty}(1+u^2)^{-\delta}du\\
&\quad=\frac{b_s^{1-2\delta}X_s^{1-2\delta}}{2\delta-1}
+O\left(b_s^{1-2\delta}X_s^{-2\delta-1}\right)\\
&\quad=\frac{t_0(s)^{1-2\delta}}{2\delta-1}
+O\left(a^{-2\delta-1}\right),
\end{aligned}
\end{equation}
with an error uniform in $\theta$. Moreover, we have:
\begin{equation}\label{ch12:equation:cylinder_t0_expansion}
t_0(s)^{1-2\delta}
=a^{1-2\delta}\left(1-\frac{s^2}{a^2}\right)^{(1-2\delta)/2}
=a^{1-2\delta}\left(1+O(a^{-2})\right),
\end{equation}
again uniformly for $0\le s\le D$. Substitution into \eqref{ch12:equation:cylinder_T_exact_polar_product} yields
\begin{equation}\label{ch12:equation:cylinder_T_sharp_a_expansion}
T_\rho
=\frac{2|\mathbb S^{m-1}|}{2\delta-1}a^{1-2\delta}
+O(a^{-2\delta-1}).
\end{equation}
Recalling $a=\rho/2$ and multiplying by $\rho^{2\delta-1}$, we obtain
\begin{equation}\label{ch12:equation:cylinder_T_sharp_limit}
\begin{aligned}
\rho^{2\delta-1}T_\rho
&=\frac{2|\mathbb S^{m-1}|}{2\delta-1}
\left(\frac\rho2\right)^{1-2\delta}\rho^{2\delta-1}
+O(\rho^{-2})\\
&=\frac{2^{2\delta}|\mathbb S^{m-1}|}{2\delta-1}+O(\rho^{-2}).
\end{aligned}
\end{equation}
This proves the exact limiting constant stated in the theorem and is consistent with the preceding upper and lower bounds.

Combining the two limiting bounds yields
\begin{equation}
0<\frac{2|\mathbb S^{m-1}|4^{-\delta}}{2\delta-1}
\le\liminf_{\rho\to\infty}\rho^{2\delta-1}T_\rho
\le\limsup_{\rho\to\infty}\rho^{2\delta-1}T_\rho
\le\frac{2|\mathbb S^{m-1}|2^{2\delta-1}}{2\delta-1}<+\infty .
\end{equation}
In particular, we have:
\begin{equation}\label{ch12:equation:cylinder_tail_asymp_rechecked}
T_\rho\asymp\rho^{1-2\delta},
\qquad \rho^{2\delta-1}T_\rho\asymp1 .
\end{equation}
If $T_\rho=o(\rho^{1-2\delta})$ held, the middle quantity in \eqref{ch12:equation:cylinder_scaled_tail_two_sided} would tend to zero, contradicting its positive lower bound. Hence the supercritical little-$o$ improvement fails for this nonconstant example, while the critical weighted energy at $2\delta=q=1$ diverges logarithmically.

\end{proof}

\begin{proposition}
\label{ch12:proposition:nonflat_angular_tail_realization}
Let $(P^p,g_P)$ be a compact Riemannian manifold with $\operatorname{Ric}_P\ge0$, with the one-point manifold allowed when $p=0$. On
\[
M=P\times\mathbb R\times\mathbb S^1,
\qquad
N=\mathbb S^1\times\mathbb S^1,
\]
with the product metrics, define
\[
u_{a,b}(z,t,\theta)=([at],[b\theta]),
\qquad a\in\mathbb R,\quad b\in\mathbb Z,\quad a^2+b^2>0 .
\]
Then $M$ is complete, $\operatorname{Ric}_M\ge0$, $N$ is flat, and $u_{a,b}$ is a nonconstant smooth vector-section stable harmonic map with $|du_{a,b}|^2=a^2+b^2$. If $P$ is nonflat, then $M$ is nonflat; if $b\ne0$, then $u_{a,b}$ has nonzero angular derivative.

Fix $o=(z_0,0,\theta_0)$, put $A_P=\operatorname{Vol}(P)|\mathbb S^1|$, and let $r$ be the distance to $o$. There is $R_1>0$ such that
\[
\operatorname{Vol}B_R(o)\ge A_PR\qquad(R\ge R_1).
\]
Consequently, the volume hypothesis holds with $q=1$ and $\nu=A_P$. For every $\delta\ge0$, one has:
\[
W_\delta(u_{a,b})<+\infty
\quad\Longleftrightarrow\quad
\delta>\frac12 .
\]
If $\delta>1/2$ and $T_\rho=\int_{\{r>\rho/2\}}(1+r^2)^{-\delta}|du_{a,b}|^2dV$, then
\[
0<c_{a,b,P,\delta}
\le\rho^{2\delta-1}T_\rho
\le C_{a,b,P,\delta}<+\infty
\]
for all sufficiently large $\rho$. More precisely, one has:
\[
\lim_{\rho\to\infty}\rho^{2\delta-1}T_\rho
=\frac{2^{2\delta}(a^2+b^2)A_P}{2\delta-1}.
\]
In particular, $T_\rho$ is not $o(\rho^{1-2\delta})$.
\end{proposition}
\begin{proof}
Because $\mathbb S^1=\mathbb R/2\pi\mathbb Z$, the angular formula descends to the quotient precisely when
\begin{equation}\label{ch12:equation:nonflat_angular_well_defined}
[b(\theta+2\pi)]=[b\theta+2\pi b]=[b\theta]
\quad\Longleftrightarrow\quad b\in\mathbb Z .
\end{equation}
Thus the displayed $u_{a,b}$ is a well-defined smooth map under the stated condition; the real parameter $a$ requires no integrality restriction because $t\in\mathbb R$.

The product $K=P\times\mathbb S^1$ is compact, and $M=\mathbb R\times K$ is complete because both factors are complete. In an orthonormal frame adapted to the three factors, the Ricci tensor satisfies
\begin{equation}\label{ch12:equation:nonflat_angular_ricci}
\operatorname{Ric}_M(X,Y)
=\operatorname{Ric}_P(X_P,Y_P)\ge0,
\end{equation}
because the Ricci curvature of $\mathbb R$ and $\mathbb S^1$ vanishes. If $P$ has a nonzero sectional curvature at some point, the same nonzero plane in $TP$ yields a nonzero sectional curvature of $M$; thus $M$ is nonflat whenever $P$ is nonflat.

The functions $t$ and $\theta$ are the unit-speed coordinates on the two circular factors in $M=\mathbb R\times P\times\mathbb S^1$. Their product connection satisfies
\begin{equation}\label{ch12:equation:nonflat_angular_hessians}
\nabla^2t=0,
\qquad
\nabla^2\theta=0,
\qquad
|dt|^2=|d\theta|^2=1,
\qquad
\langle dt,d\theta\rangle=0 .
\end{equation}
Let $E_1,E_2$ be the parallel unit coordinate fields on the two target circles. The differential of the map is
\begin{equation}\label{ch12:equation:nonflat_angular_differential}
du_{a,b}=aE_1\otimes dt+bE_2\otimes d\theta .
\end{equation}
Composition with the target geodesics $t\mapsto[at]$ and $\theta\mapsto[b\theta]$ therefore yields
\begin{equation}\label{ch12:equation:nonflat_angular_tension}
\tau(u_{a,b})
=aE_1\,\Delta t+bE_2\,\Delta\theta=0 .
\end{equation}
Equation \eqref{ch12:equation:nonflat_angular_differential} and the orthogonality in \eqref{ch12:equation:nonflat_angular_hessians} yield
\begin{equation}\label{ch12:equation:nonflat_angular_energy_density}
|du_{a,b}|^2=a^2|dt|^2+b^2|d\theta|^2=a^2+b^2>0 .
\end{equation}
Thus $u_{a,b}$ is nonconstant, and its angular component is $bE_2\,d\theta$, which is nonzero precisely when $b\ne0$.

The target coordinate fields $E_1,E_2$ trivialize $u_{a,b}^*TN$ by parallel sections. Every compactly supported smooth section has the unique expression $V=V^1E_1+V^2E_2$, and
\begin{equation}\label{ch12:equation:nonflat_angular_pullback_covariant_derivative}
\nabla^{u^*TN}V=dV^1\otimes E_1+dV^2\otimes E_2,
\qquad
|\nabla^{u^*TN}V|^2=|dV^1|^2+|dV^2|^2 .
\end{equation}
Since $R^N=0$, the second variation becomes
\begin{equation}\label{ch12:equation:nonflat_angular_stability}
Q_{u_{a,b}}(V,V)
=\int_M\left(|dV^1|^2+|dV^2|^2\right)dV\ge0 .
\end{equation}
This verifies vector-section stability without using scalar Bochner stability.

Let $D=\operatorname{diam}K$. Projection onto $\mathbb R$ decreases lengths, while a minimizing curve in $K$ followed by a real segment yields an admissible path. Consequently,
\begin{equation}\label{ch12:equation:nonflat_angular_distance_two_sided}
|t|\le r(z,t,\theta)\le |t|+D .
\end{equation}
For $R>D$, these inequalities imply the inclusions
\begin{equation}\label{ch12:equation:nonflat_angular_ball_inclusions}
(-R+D,R-D)\times K
\subset B_R(o)
\subset(-R,R)\times K .
\end{equation}
Because $dV_M=dt\,dV_K$ and $\operatorname{Vol}K=A_P$, integration yields
\begin{equation}\label{ch12:equation:nonflat_angular_volume_two_sided}
2(R-D)A_P\le\operatorname{Vol}B_R(o)\le2RA_P .
\end{equation}
Taking $R_1=2D$ when $D>0$ (and any $R_1>0$ when $D=0$) yields
\begin{equation}\label{ch12:equation:nonflat_angular_volume_lower}
\operatorname{Vol}B_R(o)\ge A_PR
\qquad(R\ge R_1),
\end{equation}
which is exactly the stated volume condition with $q=1$.

For the weighted energy, equations \eqref{ch12:equation:nonflat_angular_energy_density} and \eqref{ch12:equation:nonflat_angular_distance_two_sided} give
\begin{equation}\label{ch12:equation:nonflat_angular_weight_upper}
W_\delta(u_{a,b})
\le(a^2+b^2)A_P\int_{\mathbb R}(1+t^2)^{-\delta}dt .
\end{equation}
Conversely, $(|t|+D)^2\le2t^2+2D^2$ implies
\begin{equation}\label{ch12:equation:nonflat_angular_weight_comparison}
1+r^2\le(2+2D^2)(1+t^2),
\end{equation}
and hence
\begin{equation}\label{ch12:equation:nonflat_angular_weight_lower}
W_\delta(u_{a,b})
\ge(a^2+b^2)A_P(2+2D^2)^{-\delta}
\int_{\mathbb R}(1+t^2)^{-\delta}dt .
\end{equation}
The real-line integral has the exact dichotomy
\begin{equation}\label{ch12:equation:nonflat_angular_real_line_dichotomy}
\int_{\mathbb R}(1+t^2)^{-\delta}dt<+\infty
\quad\Longleftrightarrow\quad2\delta>1 .
\end{equation}
Indeed, if $\delta>1/2$, then
\begin{equation}\label{ch12:equation:nonflat_angular_real_line_upper}
\int_{\mathbb R}(1+t^2)^{-\delta}dt
\le2+2\int_1^\infty t^{-2\delta}dt
=2+\frac2{2\delta-1}<+\infty .
\end{equation}
If $0<\delta<1/2$, then for $A>1$, the following holds:
\begin{equation}\label{ch12:equation:nonflat_angular_real_line_subcritical}
\int_0^A(1+t^2)^{-\delta}dt
\ge2^{-\delta}\int_1^At^{-2\delta}dt
=\frac{2^{-\delta}}{1-2\delta}(A^{1-2\delta}-1)\longrightarrow+\infty .
\end{equation}
At $\delta=0$ the integrand is one, and at $\delta=1/2$ the primitive is
\begin{equation}\label{ch12:equation:nonflat_angular_real_line_endpoint}
\int_0^A(1+t^2)^{-1/2}dt
=\operatorname{arsinh}A
=\log\left(A+\sqrt{1+A^2}\right)\longrightarrow+\infty .
\end{equation}
Combining these formulas with the two-sided bounds for $W_\delta$ proves the asserted finiteness dichotomy.

\pagebreak[4]
For the exterior tail, first observe that for every $a\ge1$, one has:
\begin{equation}\label{ch12:equation:nonflat_angular_tail_primitive}
\frac{a^{1-2\delta}}{2\delta-1}
-\frac{\delta}{2\delta+1}a^{-2\delta-1}
\le\int_a^\infty(1+t^2)^{-\delta}dt
\le\frac{a^{1-2\delta}}{2\delta-1}.
\end{equation}
The upper bound follows from $1+t^2\ge t^2$. For the lower bound, convexity yields
\begin{equation}
(1+t^2)^{-\delta}
=t^{-2\delta}(1+t^{-2})^{-\delta}
\ge t^{-2\delta}-\delta t^{-2\delta-2},
\end{equation}
and integration of the last two terms proves \eqref{ch12:equation:nonflat_angular_tail_primitive}.

Set $a_\rho=\rho/2-D$ and take $\rho$ large enough that $a_\rho\ge\rho/4\ge1$. If $r>\rho/2$, then \eqref{ch12:equation:nonflat_angular_distance_two_sided} forces $|t|>a_\rho$. Since $r\ge|t|$, enlargement to this cylindrical region yields
\begin{equation}\label{ch12:equation:nonflat_angular_T_upper}
\begin{aligned}
T_\rho
&\le2(a^2+b^2)A_P\int_{a_\rho}^{\infty}(1+t^2)^{-\delta}dt\\
&\le\frac{2(a^2+b^2)A_P}{2\delta-1}a_\rho^{1-2\delta}\\
&\le\frac{2(a^2+b^2)A_P4^{2\delta-1}}{2\delta-1}\rho^{1-2\delta}.
\end{aligned}
\end{equation}
For the reverse bound, restrict to $|t|>\rho$ with $\rho\ge\max\{1,D\}$. On this region, the following holds:
\begin{equation}\label{ch12:equation:nonflat_angular_tail_lower_region}
r\ge|t|>\rho/2,
\qquad
r\le|t|+D\le2|t|,
\qquad
1+r^2\le4(1+t^2).
\end{equation}
Therefore
\begin{equation}\label{ch12:equation:nonflat_angular_T_lower}
\begin{aligned}
T_\rho
&\ge2(a^2+b^2)A_P4^{-\delta}
\int_\rho^\infty(1+t^2)^{-\delta}dt\\
&\ge2(a^2+b^2)A_P4^{-\delta}
\left[\frac1{2\delta-1}-\frac{\delta}{2\delta+1}\rho^{-2}\right]
\rho^{1-2\delta}.
\end{aligned}
\end{equation}
For all sufficiently large $\rho$, the bracket is at least $(2(2\delta-1))^{-1}$. Multiplying \eqref{ch12:equation:nonflat_angular_T_upper} and \eqref{ch12:equation:nonflat_angular_T_lower} by $\rho^{2\delta-1}$ consequently produces positive finite constants such that
\begin{equation}\label{ch12:equation:nonflat_angular_scaled_tail}
0<c_{a,b,P,\delta}
\le\rho^{2\delta-1}T_\rho
\le C_{a,b,P,\delta}<+\infty .
\end{equation}
The exact limiting constant follows from the same product-distance mechanism as in the cylinder calculation. For $q=(z,\theta)\in K$, put $s(q)=d_K((z_0,\theta_0),q)$ and $A_0=\rho/2$. Product geometry yields
\begin{equation}\label{ch12:equation:nonflat_angular_product_distance_exact}
r(t,q)^2=t^2+s(q)^2,
\qquad 0\le s(q)\le D .
\end{equation}
For $A_0>D$, the exact tail representation is therefore
\begin{equation}\label{ch12:equation:nonflat_angular_T_exact_product}
T_\rho=2(a^2+b^2)\int_K\int_{\sqrt{A_0^2-s(q)^2}}^\infty
(1+s(q)^2+t^2)^{-\delta}dt\,dV_K(q).
\end{equation}
The uniform inner-integral expansion \eqref{ch12:equation:cylinder_inner_tail_uniform_expansion} and the endpoint expansion \eqref{ch12:equation:cylinder_t0_expansion} depend only on $0\le s(q)\le D$, not on the geometry of $K$. Applying them with $A_0$ in place of $a$ yields
\begin{equation}\label{ch12:equation:nonflat_angular_inner_uniform}
\int_{\sqrt{A_0^2-s(q)^2}}^\infty(1+s(q)^2+t^2)^{-\delta}dt
=\frac{A_0^{1-2\delta}}{2\delta-1}+O(A_0^{-2\delta-1}),
\end{equation}
uniformly in $q$. Since $\operatorname{Vol}K=A_P$, integration over $K$ yields
\begin{equation}\label{ch12:equation:nonflat_angular_T_sharp_expansion}
T_\rho=\frac{2(a^2+b^2)A_P}{2\delta-1}A_0^{1-2\delta}
+O(A_0^{-2\delta-1}).
\end{equation}
Substituting $A_0=\rho/2$ consequently proves
\begin{equation}\label{ch12:equation:nonflat_angular_T_sharp_limit}
\rho^{2\delta-1}T_\rho
=\frac{2^{2\delta}(a^2+b^2)A_P}{2\delta-1}+O(\rho^{-2})
\longrightarrow\frac{2^{2\delta}(a^2+b^2)A_P}{2\delta-1}.
\end{equation}
If $T_\rho=o(\rho^{1-2\delta})$, the middle quantity would tend to zero, contradicting the positive lower bound. Thus the obstruction persists on every nonflat choice of $P$ and for every map with nonzero angular component.
\end{proof}

\section{Local Estimates and Energy Tails}\label{ch12:section:core_theorem_complete_proofs}

\begin{proof}[Proof of Theorem~\ref{ch12:theorem:low_dim_stable_harmonic_map_constant_theorem}]
Put
\begin{equation}
e(u):=\frac12|du|^2,
\qquad
w_\delta(y):=(1+r(y)^2)^{-\delta},
\qquad
W_\delta(u)=\int_Mw_\delta|du|^2dV .
\label{ch12:equation:main_liouville_energy_weight_definitions}
\end{equation}
We first verify the curvature signs entering the Bochner identity \eqref{ch12:equation:bochner_identity_harmonic_map}. With $Y_i=du(e_i)$, the domain term is the quadratic Ricci contraction
\begin{equation}\label{ch12:equation:main_liouville_ricci_contraction}
\operatorname{Ric}_M(du,du)
=\sum_{i,j}\operatorname{Ric}_M(e_i,e_j)\langle Y_i,Y_j\rangle
=\sum_i\operatorname{Ric}_M(du(e_i),du(e_i))\ge0 .
\end{equation}
For the target term, a pair $(Y_i,Y_j)$ spanning a two-plane satisfies
\begin{equation}\label{ch12:equation:main_liouville_target_plane}
\langle R^N(Y_i,Y_j)Y_j,Y_i\rangle
=K^N(Y_i,Y_j)\left(|Y_i|^2|Y_j|^2-\langle Y_i,Y_j\rangle^2\right)\le0 ,
\end{equation}
because $K_N\le0$ and the Gram determinant is nonnegative by Cauchy--Schwarz. If the pair is linearly dependent, the curvature tensor and the Gram determinant both vanish. Summing over all pairs consequently yields
\begin{equation}\label{ch12:equation:main_liouville_target_sum}
-\sum_{i,j}\langle R^N(Y_i,Y_j)Y_j,Y_i\rangle
=\sum_{i,j}\bigl(-K^N(Y_i,Y_j)\bigr)
\left(|Y_i|^2|Y_j|^2-\langle Y_i,Y_j\rangle^2\right)\ge0 ,
\end{equation}
where $K^N(Y_i,Y_j)$ may be assigned arbitrarily on dependent pairs because their coefficient is zero. Substitution into the Bochner identity yields the explicit inequality
\begin{equation}\label{ch12:equation:main_liouville_bochner_subharmonic}
\begin{aligned}
\Delta e(u)
={}&|\nabla du|^2+\operatorname{Ric}_M(du,du)
-\sum_{i,j}\langle R^N(Y_i,Y_j)Y_j,Y_i\rangle\\
\ge{}&|\nabla du|^2\ge0 .
\end{aligned}
\end{equation}
Thus $e(u)$ is a nonnegative smooth subharmonic function. Apply the real Riemannian mean value inequality \cite[Theorem~4.1]{ch06:BergerDallAraSon2020} with integral radius $\rho/2$, Ricci lower bound $K=0$, $\lambda=0$, exponent $q_{\mathrm{mv}}=1$, and the fixed shrink parameter $\delta_{\mathrm{mv}}=1/4$. The theorem requires the ball of radius $2(\rho/2)=\rho$ to avoid the boundary, which is automatic here, and its pointwise conclusion at $x$ lies well inside $B(x,(1-\delta_{\mathrm{mv}})\rho/2)$. Its constant depends only on $(\delta_{\mathrm{mv}},q_{\mathrm{mv}},\lambda(\rho/2)^2,(\rho/2)\sqrt{-K})=(1/4,1,0,0)$; consequently, we may denote it by $C_m$ independently of $x$ and $\rho$. The resulting estimate is
\begin{equation}\label{ch12:equation:main_liouville_mean_value_exact}
e(u)(x)\le\frac{C_m}{\operatorname{Vol}B_{\rho/2}(x)}
\int_{B_{\rho/2}(x)}e(u)dV
=\frac{C_m}{2\operatorname{Vol}B_{\rho/2}(x)}
\int_{B_{\rho/2}(x)}|du|^2dV
\end{equation}
for every $x\in M$ and every $\rho>0$. The radius $\rho/2$, rather than $\rho$, is essential for the exterior-ball inclusion below.

Choose $R_1>0$ so that
\begin{equation}\label{ch12:equation:main_liouville_volume_threshold}
\operatorname{Vol}B_R(o)\ge\nu R^q
\qquad(R\ge R_1).
\end{equation}
Fix $x$ and write $\rho=r(x)$. The estimates in the remainder of this proof are uniform whenever
\begin{equation}
\rho\ge\max\{2,2R_1\}.
\end{equation}
Define the exterior weighted tail by
\begin{equation}\label{ch12:equation:main_liouville_exterior_tail_definition}
T_\rho:=\int_{\{r>\rho/2\}}w_\delta|du|^2dV .
\end{equation}
Finiteness of $W_\delta(u)$ first yields the uniform bound
\begin{equation}\label{ch12:equation:main_liouville_tail_uniform_bound}
0\le T_\rho\le\int_Mw_\delta|du|^2dV=W_\delta(u)<+\infty .
\end{equation}
More precisely, if $\rho_j\to\infty$, then for each fixed $y\in M$ the indicators satisfy
\begin{equation}
\mathbf 1_{\{r>\rho_j/2\}}(y)\longrightarrow0,
\end{equation}
while the integrands satisfy the domination
\begin{equation}
0\le \mathbf 1_{\{r>\rho_j/2\}}w_\delta|du|^2
\le w_\delta|du|^2\in L^1(M).
\end{equation}
Dominated convergence consequently yields
\begin{equation}\label{ch12:equation:main_liouville_tail_dominated_convergence}
\lim_{\rho\to\infty}T_\rho=0 .
\end{equation}
No rate for this limit is assumed in either the subcritical or the critical case.

For $y\in B_{\rho/2}(x)$, the triangle inequality applied in both directions yields
\begin{equation}
r(y)=d_g(o,y)\ge d_g(o,x)-d_g(x,y)>\rho-\frac\rho2=\frac\rho2,
\end{equation}
and
\begin{equation}
r(y)=d_g(o,y)\le d_g(o,x)+d_g(x,y)<\rho+\frac\rho2=\frac{3\rho}{2}.
\end{equation}
Hence
\begin{equation}\label{ch12:equation:main_liouville_exterior_ball_inclusion}
B_{\rho/2}(x)\subset\left\{y:\frac\rho2<r(y)<\frac{3\rho}{2}\right\}
\subset\{y:r(y)>\rho/2\}.
\end{equation}
On this ball, the radial weight satisfies the two-sided bounds
\begin{equation}
\left(1+\frac{9\rho^2}{4}\right)^{-\delta}
\le w_\delta(y)
\le\left(1+\frac{\rho^2}{4}\right)^{-\delta}.
\end{equation}
For the numerator in \eqref{ch12:equation:main_liouville_mean_value_exact}, we restore the weight pointwise rather than assuming an energy-growth law:
\begin{equation}
\begin{aligned}
|du(y)|^2
&=(1+r(y)^2)^\delta w_\delta(y)|du(y)|^2\\
&\le\left(1+\frac{9\rho^2}{4}\right)^\delta w_\delta(y)|du(y)|^2 .
\end{aligned}
\end{equation}
Integration over the ball and enlargement of the weighted integral by nonnegativity give
\begin{equation}\label{ch12:equation:main_liouville_weight_restoration_exact}
\begin{aligned}
\int_{B_{\rho/2}(x)}|du|^2dV
&\le\left(1+\frac{9\rho^2}{4}\right)^\delta
\int_{B_{\rho/2}(x)}w_\delta|du|^2dV\\
&\le\left(1+\frac{9\rho^2}{4}\right)^\delta
\int_{\{r>\rho/2\}}w_\delta|du|^2dV\\
&=\left(1+\frac{9\rho^2}{4}\right)^\delta T_\rho .
\end{aligned}
\end{equation}
The second inclusion in \eqref{ch12:equation:main_liouville_exterior_ball_inclusion} is exactly what justifies the last enlargement.

The volume denominator is centered at $x$, whereas the hypothesized lower bound is centered at $o$. If $y\in B_{\rho/2}(o)$, then
\begin{equation}
d_g(x,y)\le d_g(x,o)+d_g(o,y)<\rho+\frac\rho2=\frac{3\rho}{2}.
\end{equation}
Consequently,
\begin{equation}\label{ch12:equation:main_liouville_volume_center_inclusion}
B_{\rho/2}(o)\subset B_{3\rho/2}(x).
\end{equation}
Bishop--Gromov comparison at the same center $x$ and at the two radii $\rho/2<3\rho/2$ yields
\begin{equation}
\frac{\operatorname{Vol}B_{\rho/2}(x)}{(\rho/2)^m}
\ge\frac{\operatorname{Vol}B_{3\rho/2}(x)}{(3\rho/2)^m}.
\end{equation}
Multiplying by $(\rho/2)^m$ and using \eqref{ch12:equation:main_liouville_volume_center_inclusion} yields
\begin{equation}
\begin{aligned}
\operatorname{Vol}B_{\rho/2}(x)
&\ge\frac{(\rho/2)^m}{(3\rho/2)^m}
\operatorname{Vol}B_{3\rho/2}(x)\\
&=3^{-m}\operatorname{Vol}B_{3\rho/2}(x)\\
&\ge3^{-m}\operatorname{Vol}B_{\rho/2}(o).
\end{aligned}
\end{equation}
Since $\rho/2\ge R_1$, the assumed lower volume bound now yields
\begin{equation}\label{ch12:equation:main_liouville_volume_transfer_exact}
\operatorname{Vol}B_{\rho/2}(x)
\ge3^{-m}\nu\left(\frac\rho2\right)^q
=3^{-m}2^{-q}\nu\rho^q ,
\end{equation}
and consequently
\begin{equation}\label{ch12:equation:main_liouville_volume_reciprocal_exact}
\frac1{\operatorname{Vol}B_{\rho/2}(x)}
\le3^m2^q\nu^{-1}\rho^{-q}.
\end{equation}
Every constant in this estimate is independent of $x$ and $\rho$.

Insertion of \eqref{ch12:equation:main_liouville_weight_restoration_exact} and \eqref{ch12:equation:main_liouville_volume_reciprocal_exact} into \eqref{ch12:equation:main_liouville_mean_value_exact} produces
\begin{equation}
e(u)(x)
\le\frac{C_m}{2}3^m2^q\nu^{-1}
\rho^{-q}\left(1+\frac{9\rho^2}{4}\right)^\delta T_\rho .
\end{equation}
For $\rho\ge2$, the elementary estimate
\begin{equation}
1+\frac{9\rho^2}{4}
\le\frac{\rho^2}{4}+\frac{9\rho^2}{4}
=\frac52\rho^2
\end{equation}
implies
\begin{equation}
\left(1+\frac{9\rho^2}{4}\right)^\delta
\le\left(\frac52\right)^\delta\rho^{2\delta}.
\end{equation}
Define
\begin{equation}
C_*:=\frac{C_m}{2}3^m2^q\nu^{-1}\left(\frac52\right)^\delta .
\end{equation}
Combining the preceding three displays, we deduce the pointwise estimate
\begin{equation}\label{ch12:equation:main_liouville_pointwise_tail}
0\le e(u)(x)\le C_*\rho^{2\delta-q}T_\rho,
\qquad \rho=r(x)\ge\max\{2,2R_1\}.
\end{equation}
This inequality applies along points going to infinity through the relation $\rho=r(x)$.

If $2\delta<q$, set $a:=q-2\delta>0$. Since $T_\rho\le W_\delta(u)$, equation~\eqref{ch12:equation:main_liouville_pointwise_tail} yields
\begin{equation}
0\le e(u)(x)
\le C_*W_\delta(u)r(x)^{-a}
\longrightarrow0
\qquad(r(x)\to\infty).
\end{equation}
If $2\delta=q$, then $r(x)^{2\delta-q}=1$, and \eqref{ch12:equation:main_liouville_tail_dominated_convergence} yields instead
\begin{equation}
0\le e(u)(x)\le C_*T_{r(x)}\longrightarrow0
\qquad(r(x)\to\infty).
\end{equation}
Thus both allowed parameter ranges imply
\begin{equation}\label{ch12:equation:main_liouville_energy_vanishes_infinity}
\lim_{r(x)\to\infty}e(u)(x)=0 .
\end{equation}
The critical endpoint uses the actual tail limit $T_{r(x)}\to0$.

To convert \eqref{ch12:equation:main_liouville_energy_vanishes_infinity} into global vanishing, fix $z\in M$ and $\eta>0$. There is $S_\eta>r(z)$ such that
\begin{equation}
0\le e(u)(y)\le\eta
\qquad\text{whenever }r(y)\ge S_\eta .
\end{equation}
Completeness makes $\overline B_{S_\eta}(o)$ compact. The maximum principle for the smooth subharmonic function $e(u)$ on this compact ball therefore yields
\begin{equation}
0\le e(u)(z)
\le\max_{\overline B_{S_\eta}(o)}e(u)
=\max_{\partial B_{S_\eta}(o)}e(u)
\le\eta .
\end{equation}
Letting $\eta\downarrow0$ yields $e(u)(z)=0$. Since $z$ was arbitrary,
\begin{equation}
|du(z)|^2=2e(u)(z)=0
\qquad(z\in M).
\end{equation}
Finally, for any $x,y\in M$, connectedness supplies a smooth path $\gamma:[0,1]\to M$ joining them, and
\begin{equation}
\frac{d}{ds}(u\circ\gamma)(s)
=du_{\gamma(s)}(\gamma'(s))=0
\qquad(0\le s\le1).
\end{equation}
In every target coordinate chart the components of $u\circ\gamma$ are consequently locally constant. Connectedness of $[0,1]$ makes $u\circ\gamma$ constant; consequently, $u(x)=u(y)$. Hence $u$ is constant on $M$.
\end{proof}

\subsection{Local Regularity Estimates for Harmonic Maps}\label{ch12:subsection:local_regularity_estimates}

The following observations delimit the smooth-category hypotheses and identify the precise external inputs used in the local estimates.

We use the following form of the result in \cite[Theorem~4.1]{ch06:BergerDallAraSon2020}.
\begin{theorem}\label{ch12:lemma:local_energy_estimate}
Let $(M^m,g)$ be complete, connected, and without boundary, with $\operatorname{Ric}_M\ge0$, let $(N,h)$ have $K_N\le0$, and let $u:M\to N$ be smooth harmonic. Then
\[
\sup_{B_R(x_0)}e(u)
\le C_m\left(\sup_{y\in B_R(x_0)}\frac1{\operatorname{Vol}B_R(y)}\right)
\int_{B_{2R}(x_0)}e(u)\,dV .
\]
If $\operatorname{Vol}B_R(y)\ge\nu R^m$ for every $y\in B_R(x_0)$, then the prefactor may be replaced by $C_{m,\nu}R^{-m}$.
\end{theorem}
\begin{remark}\label{ch12:remark:local_energy_estimate_source}
The volume-normalized input in Theorem~\ref{ch12:lemma:local_energy_estimate} is \cite[Theorem~4.1]{ch06:BergerDallAraSon2020}.
\end{remark}

\begin{proposition}\label{ch12:lemma:gradient_energy_density_estimate}
For every smooth map $u:M\to N$ and every compact set $K\subset M$,
\begin{equation}\label{ch12:equation:gradient_energy_density_final}
\int_K|\nabla|du|^2|^2dV
\le4\left(\sup_K|du|^2\right)\int_K|\nabla du|^2dV<+\infty .
\end{equation}
The constant therefore depends on the local energy of $u$, not only on $K$ and $m$.
\end{proposition}
\begin{proof}
The chain rule for the pullback inner product and Cauchy--Schwarz give
\begin{equation}\label{ch12:equation:gradient_energy_density_pointwise}
\nabla|du|^2=2\langle\nabla du,du\rangle,
\qquad
|\nabla|du|^2|^2
\le4|du|^2|\nabla du|^2 .
\end{equation}
Indeed, in a local orthonormal frame $\{e_i\}$,
\begin{equation}\label{ch12:equation:gradient_energy_density_frame}
\partial_j|du|^2
=2\sum_i\langle(\nabla_jdu)(e_i),du(e_i)\rangle .
\end{equation}
Consequently,
\begin{equation}\label{ch12:equation:gradient_energy_density_sup_bound}
|\nabla|du|^2|^2
\le4\left(\sup_K|du|^2\right)|\nabla du|^2
\qquad\text{on }K .
\end{equation}
The supremum is finite because $|du|^2$ is continuous and $K$ is compact. Integrating \eqref{ch12:equation:gradient_energy_density_sup_bound} proves \eqref{ch12:equation:gradient_energy_density_final}; finiteness follows from continuity of both factors on $K$.
\end{proof}

Since the map is assumed smooth from the outset, the main theorem uses the curvature signs and the weighted integral estimates without requiring a global higher-derivative bound.

\subsection{Weighted Recovery and Tail Estimates}\label{ch12:subsection:weighted_tail_estimates}

\begin{proposition}\label{ch12:lemma:apriori_energy_growth}
Fix $x$ and set $\rho=r(x)$. Define
\[
T_\rho=\int_{\{r>\rho/2\}}(1+r^2)^{-\delta}|du|^2dV .
\]
Then
\begin{equation}\label{ch12:equation:weighted_recovery_ball}
\int_{B_{\rho/2}(x)}|du|^2dV
\le\left(1+\frac{9\rho^2}{4}\right)^\delta T_\rho .
\end{equation}
More precisely, the weighted and unweighted energies on this exterior ball satisfy
\begin{equation}\label{ch12:equation:weighted_recovery_two_sided}
\begin{aligned}
&\left(1+\frac{9\rho^2}{4}\right)^{-\delta}
\int_{B_{\rho/2}(x)}|du|^2dV\\
&\quad\le\int_{B_{\rho/2}(x)}(1+r^2)^{-\delta}|du|^2dV
\le\left(1+\frac{\rho^2}{4}\right)^{-\delta}
\int_{B_{\rho/2}(x)}|du|^2dV .
\end{aligned}
\end{equation}
\end{proposition}
\begin{proof}
For $y\in B_{\rho/2}(x)$, the two forms of the triangle inequality give
\begin{equation}\label{ch12:equation:weighted_recovery_triangle}
r(y)\ge r(x)-d_g(x,y)>\rho-\frac\rho2=\frac\rho2,
\qquad
r(y)\le r(x)+d_g(x,y)<\rho+\frac\rho2=\frac{3\rho}{2}.
\end{equation}
Thus
\begin{equation}\label{ch12:equation:weighted_recovery_ball_containment}
B_{\rho/2}(x)\subset\{y:\rho/2<r(y)<3\rho/2\}
\subset\{y:r(y)>\rho/2\}.
\end{equation}
In particular, the base point $o$ does not belong to this ball and every weight factor below is smooth there. The radial bounds yield
\begin{equation}\label{ch12:equation:weighted_recovery_weight_bounds}
1+\frac{\rho^2}{4}<1+r(y)^2<1+\frac{9\rho^2}{4}
\qquad(y\in B_{\rho/2}(x)).
\end{equation}
Since the function $s\mapsto s^{-\delta}$ is nonincreasing for $\delta\ge0$, one has:
\begin{equation}\label{ch12:equation:weighted_recovery_inverse_weight_bounds}
\left(1+\frac{9\rho^2}{4}\right)^{-\delta}
\le(1+r(y)^2)^{-\delta}
\le\left(1+\frac{\rho^2}{4}\right)^{-\delta}.
\end{equation}
Multiplication by $|du(y)|^2\ge0$ and integration over the ball therefore give
\begin{equation}\label{ch12:equation:weighted_recovery_double_integral}
\begin{aligned}
&\left(1+\frac{9\rho^2}{4}\right)^{-\delta}
\int_{B_{\rho/2}(x)}|du|^2dV\\
&\quad\le\int_{B_{\rho/2}(x)}(1+r^2)^{-\delta}|du|^2dV
\le\left(1+\frac{\rho^2}{4}\right)^{-\delta}
\int_{B_{\rho/2}(x)}|du|^2dV ,
\end{aligned}
\end{equation}
which is the asserted two-sided comparison.

For the restoration estimate, write the unweighted integrand exactly as
\begin{equation}\label{ch12:equation:weighted_recovery_pointwise_identity}
|du(y)|^2=(1+r(y)^2)^\delta(1+r(y)^2)^{-\delta}|du(y)|^2 .
\end{equation}
On the same ball, the following holds:
\begin{equation}\label{ch12:equation:weighted_recovery_pointwise_upper}
|du(y)|^2
\le\left(1+\frac{9\rho^2}{4}\right)^\delta
(1+r(y)^2)^{-\delta}|du(y)|^2 .
\end{equation}
Integration and nonnegativity of the weighted integrand yield
\begin{equation}\label{ch12:equation:weighted_recovery_integral_chain}
\begin{aligned}
\int_{B_{\rho/2}(x)}|du|^2dV
&\le\left(1+\frac{9\rho^2}{4}\right)^\delta
\int_{B_{\rho/2}(x)}(1+r^2)^{-\delta}|du|^2dV\\
&\le\left(1+\frac{9\rho^2}{4}\right)^\delta
\int_{\{r>\rho/2\}}(1+r^2)^{-\delta}|du|^2dV\\
&=\left(1+\frac{9\rho^2}{4}\right)^\delta T_\rho .
\end{aligned}
\end{equation}
The domain enlargement in the second line is justified by \eqref{ch12:equation:weighted_recovery_ball_containment}; no comparison with $\operatorname{Vol}B_R$ or an energy-growth hypothesis is used. For the scale comparison, if $\rho\ge2$, then
\begin{equation}\label{ch12:equation:weighted_recovery_large_rho_weight}
1+\frac{9\rho^2}{4}\le\frac52\rho^2,
\qquad
\left(1+\frac{9\rho^2}{4}\right)^\delta
\le\left(\frac52\right)^\delta\rho^{2\delta}.
\end{equation}
Thus the restored ball energy is at most $(5/2)^\delta\rho^{2\delta}T_\rho$ for large $\rho$, while the exact factor in \eqref{ch12:equation:weighted_recovery_ball} remains available when sharper constants are needed. For $\delta=0$, all weight factors equal one and the preceding estimates reduce to the exact inclusion inequality
\begin{equation}
\int_{B_{\rho/2}(x)}|du|^2dV
\le\int_{\{r>\rho/2\}}|du|^2dV=T_\rho .
\end{equation}
This provides a useful consistency check: no spurious power of $\rho$ remains when the weight is absent. For general $\delta\ge0$, the tail domains are nested, one has:
\begin{equation}
\rho_1\le\rho_2
\quad\Longrightarrow\quad
\{r>\rho_2/2\}\subset\{r>\rho_1/2\}
\quad\Longrightarrow\quad T_{\rho_2}\le T_{\rho_1},
\end{equation}
because the weighted integrand is nonnegative. This monotonicity is used in the subsequent dyadic and continuous-radius comparisons.

The identity map on $\mathbb R^m$ has $\int_{B_R}|du|^2dx=m\omega_mR^m$; consequently, this restoration formula cannot be replaced by a universal $CR^2$ growth assertion for every $m>2$.
\end{proof}
\begin{remark}
Proposition~\ref{ch12:lemma:apriori_energy_growth} is a weight-restoration estimate on a specified exterior ball, derived directly from the ball inclusion and the radial weight rather than from an a priori quadratic energy-growth law.
\end{remark}

\begin{proof}[Proof of Theorem~\ref{ch12:theorem:supercritical_weighted_liouville_tail}]
Set $\rho=r(x)$ and choose $R_1$ so that the assumed volume lower bound holds for every $R\ge R_1$. The nonnegative function $e(u)$ is subharmonic by the Bochner identity and the curvature signs. The volume-normalized mean value inequality on $B_{\rho/2}(x)$ therefore yields
\begin{equation}\label{ch12:equation:tail_lemma_mean_value}
e(u)(x)
\le\frac{C_m}{\operatorname{Vol}B_{\rho/2}(x)}
\int_{B_{\rho/2}(x)}e(u)dV
=\frac{C_m}{2\operatorname{Vol}B_{\rho/2}(x)}
\int_{B_{\rho/2}(x)}|du|^2dV .
\end{equation}
The denominator must be estimated at the center $x$, not only at $o$. The inclusion used for this transfer is
\begin{equation}\label{ch12:equation:tail_lemma_ball_inclusion}
B_{\rho/2}(o)\subset B_{3\rho/2}(x),
\end{equation}
because $d(x,y)\le d(x,o)+d(o,y)<3\rho/2$ for every $y\in B_{\rho/2}(o)$. Bishop--Gromov comparison at the two radii $\rho/2$ and $3\rho/2$ yields
\begin{equation}\label{ch12:equation:tail_lemma_bishop_gromov}
\frac{\operatorname{Vol}B_{\rho/2}(x)}{(\rho/2)^m}
\ge\frac{\operatorname{Vol}B_{3\rho/2}(x)}{(3\rho/2)^m}.
\end{equation}
Combining this with \eqref{ch12:equation:tail_lemma_ball_inclusion} and the volume lower bound at radius $\rho/2$ yields the following estimate for $\rho\ge2R_1$:
\begin{equation}\label{ch12:equation:tail_lemma_volume_transfer}
\begin{aligned}
\operatorname{Vol}B_{\rho/2}(x)
&\ge3^{-m}\operatorname{Vol}B_{3\rho/2}(x)\\
&\ge3^{-m}\operatorname{Vol}B_{\rho/2}(o)
\ge3^{-m}\nu(\rho/2)^q .
\end{aligned}
\end{equation}
Equivalently, we have:
\begin{equation}\label{ch12:equation:tail_lemma_reciprocal_volume}
\frac1{\operatorname{Vol}B_{\rho/2}(x)}
\le3^m2^q\nu^{-1}\rho^{-q}.
\end{equation}
Proposition~\ref{ch12:lemma:apriori_energy_growth} supplies the exact weight restoration
\begin{equation}\label{ch12:equation:tail_lemma_weight_restoration}
\int_{B_{\rho/2}(x)}|du|^2dV
\le\left(1+\frac{9\rho^2}{4}\right)^\delta T_\rho .
\end{equation}
Substitution of \eqref{ch12:equation:tail_lemma_reciprocal_volume} and \eqref{ch12:equation:tail_lemma_weight_restoration} into \eqref{ch12:equation:tail_lemma_mean_value} yields
\begin{equation}\label{ch12:equation:tail_lemma_before_large_rho}
e(u)(x)
\le\frac{C_m}{2}3^m2^q\nu^{-1}
\rho^{-q}\left(1+\frac{9\rho^2}{4}\right)^\delta T_\rho .
\end{equation}
For $\rho\ge2$, one has:
\begin{equation}\label{ch12:equation:tail_lemma_large_rho_weight}
1+\frac{9\rho^2}{4}\le\frac52\rho^2,
\qquad
\left(1+\frac{9\rho^2}{4}\right)^\delta
\le\left(\frac52\right)^\delta\rho^{2\delta}.
\end{equation}
Consequently,
\begin{equation}\label{ch12:equation:tail_lemma_pointwise_exact_constant}
e(u)(x)\le C\rho^{2\delta-q}T_\rho,
\qquad
C=\frac{C_m}{2}3^m2^q\nu^{-1}\left(\frac52\right)^\delta ,
\end{equation}
whenever $\rho\ge\max\{2,2R_1\}$. Every factor in $C$ is independent of $x$ and $\rho$.

If $2\delta>q$ and $T_\rho=o(\rho^{q-2\delta})$, define
\begin{equation}\label{ch12:equation:tail_lemma_little_o_function}
\omega(\rho):=\rho^{2\delta-q}T_\rho .
\end{equation}
By hypothesis $\omega(\rho)\to0$, and \eqref{ch12:equation:tail_lemma_pointwise_exact_constant} becomes
\begin{equation}\label{ch12:equation:tail_lemma_energy_vanishes}
0\le e(u)(x)\le C\omega(r(x))\longrightarrow0
\qquad(r(x)\to\infty).
\end{equation}
To deduce global vanishing, fix $z\in M$ and $\eta>0$. Equation~\eqref{ch12:equation:tail_lemma_energy_vanishes} supplies $S_\eta>r(z)$ such that
\begin{equation}\label{ch12:equation:tail_lemma_boundary_smallness}
0\le e(u)(y)\le\eta
\qquad(y\in\partial B_{S_\eta}(o)).
\end{equation}
The maximum principle for the subharmonic function $e(u)$ on $\overline B_{S_\eta}(o)$ then yields
\begin{equation}\label{ch12:equation:tail_lemma_maximum_principle}
0\le e(u)(z)
\le\max_{\partial B_{S_\eta}(o)}e(u)\le\eta .
\end{equation}
Letting $\eta\downarrow0$ shows $e(u)(z)=0$. Since $z$ is arbitrary, one has:
\begin{equation}\label{ch12:equation:tail_lemma_du_zero}
|du|^2=2e(u)=0
\quad\text{everywhere on }M,
\end{equation}
and connectedness implies that $u$ is constant.

For the dyadic formulation, the annuli are pairwise disjoint and satisfy
\begin{equation}\label{ch12:equation:tail_lemma_dyadic_cover}
\{r>2^{J-1}\}
=\bigcup_{j\ge J-1}\{2^j<r\le2^{j+1}\}.
\end{equation}
The weighted energy is finite; consequently, countable additivity and Tonelli's theorem give the exact tail identity
\begin{equation}\label{ch12:equation:tail_lemma_dyadic_tail}
T_{2^J}
=\int_{\{r>2^{J-1}\}}(1+r^2)^{-\delta}|du|^2dV
=\sum_{j\ge J-1}D_j .
\end{equation}
Multiplication by $2^{J(2\delta-q)}$ therefore yields
\begin{equation}\label{ch12:equation:tail_lemma_dyadic_product}
(2^J)^{2\delta-q}T_{2^J}
=2^{J(2\delta-q)}\sum_{j\ge J-1}D_j .
\end{equation}
Thus the continuous condition along the sequence $\rho=2^J$ is exactly the stated dyadic condition.

It remains to pass between dyadic and all radii in the supercritical case. Put
\begin{equation}\label{ch12:equation:tail_lemma_supercritical_a}
a=2\delta-q>0,
\qquad 2^J\le\rho\le2^{J+1}.
\end{equation}
The exterior tails are nonincreasing because their domains shrink with $\rho$. Since $\rho/2\ge2^{J-1}$, the following holds:
\begin{equation}\label{ch12:equation:tail_lemma_tail_monotonicity}
0\le T_\rho\le T_{2^J}.
\end{equation}
Also $\rho^a\le(2^{J+1})^a=2^a(2^J)^a$, and hence
\begin{equation}\label{ch12:equation:tail_lemma_continuous_from_dyadic}
0\le\rho^aT_\rho
\le2^a(2^J)^aT_{2^J}
=2^a\,2^{J(2\delta-q)}\sum_{j\ge J-1}D_j .
\end{equation}
As $\rho\to\infty$, the integer $J=\lfloor\log_2\rho\rfloor$ tends to infinity; consequently, the dyadic hypothesis makes the right-hand side tend to zero. Therefore $\rho^aT_\rho\to0$. Conversely, if the continuous condition holds, restricting to $\rho=2^J$ and using \eqref{ch12:equation:tail_lemma_dyadic_product} immediately yields the dyadic condition. This proves equivalence without treating $\rho$ as an independent variable while the point $x$ is fixed.
\end{proof}

\begin{corollary}\label{ch12:corollary:critical_dimension_rigidity_dichotomy_corollary}
Let $(M^m,g)$ be complete, connected, and without boundary, with $\operatorname{Ric}_M\ge0$, let $(N,h)$ have $K_N\le0$, and let $u:M\to N$ be smooth harmonic. Suppose that there are $q>0$ and $\nu>0$ such that $\operatorname{Vol}B_R(o)\ge\nu R^q$ for all sufficiently large $R$ and that $W_\delta(u)<\infty$ for some $\delta\ge0$, without imposing an upper bound on $\delta$ before the cases are distinguished. Then:
\begin{enumerate}
\item if $0\le\delta\le q/2$ and $W_\delta(u)<\infty$, then $u$ is constant;
\item if $2\delta>q$, the same conclusion holds under the additional assumption
\[
T_\rho:=\int_{\{r>\rho/2\}}(1+r^2)^{-\delta}|du|^2dV
=o(\rho^{q-2\delta});
\]
\item for every integer $m\ge2$ and every $\delta>1/2$, the map $u(t,\theta)=[t]$ on $M=\mathbb R\times\mathbb S^{m-1}$ into $N=\mathbb S^1$ is a nonconstant smooth vector-section stable harmonic map satisfying
\[
\operatorname{Ric}_M\ge0,\qquad
\operatorname{Vol}B_R(o)\ge|\mathbb S^{m-1}|R\quad(R\ge2D),
\]
\[
W_\delta(u)<+\infty,\qquad q=1,\qquad 2\delta>q,
\qquad T_\rho\asymp\rho^{1-2\delta}
=\rho^{q-2\delta},
\]
where $D=\operatorname{diam}(\mathbb S^{m-1})$. Thus finiteness of $W_\delta(u)$ alone cannot replace the additional assumption in (2).
\end{enumerate}
\end{corollary}
\begin{proof}
For part (1), the condition $0\le\delta\le q/2$ is exactly the hypothesis of Theorem~\ref{ch12:theorem:low_dim_stable_harmonic_map_constant_theorem}. That theorem yields
\begin{equation}\label{ch12:equation:parameter_dichotomy_part1}
du\equiv0,
\end{equation}
and connectedness of $M$ implies that $u$ is constant.

For part (2), set
\begin{equation}\label{ch12:equation:parameter_dichotomy_T_definition}
T_\rho=\int_{\{r>\rho/2\}}(1+r^2)^{-\delta}|du|^2dV .
\end{equation}
Theorem~\ref{ch12:theorem:supercritical_weighted_liouville_tail} yields a constant $C$, independent of $x$ and $\rho$, such that
\begin{equation}\label{ch12:equation:parameter_dichotomy_pointwise}
0\le e(u)(x)\le C\rho^{2\delta-q}T_\rho,
\qquad \rho=r(x)\ \text{sufficiently large}.
\end{equation}
The additional little-$o$ hypothesis allows us to write
\begin{equation}\label{ch12:equation:parameter_dichotomy_omega_definition}
\omega(\rho):=\rho^{2\delta-q}T_\rho,
\qquad \omega(\rho)\longrightarrow0
\qquad(\rho\to\infty).
\end{equation}
Substitution into \eqref{ch12:equation:parameter_dichotomy_pointwise} yields
\begin{equation}\label{ch12:equation:parameter_dichotomy_energy_at_infinity}
0\le e(u)(x)\le C\omega(r(x))\longrightarrow0
\qquad(r(x)\to\infty).
\end{equation}
Fix $z\in M$ and $\eta>0$. There is $S_\eta>r(z)$ such that
\begin{equation}\label{ch12:equation:parameter_dichotomy_boundary_eta}
0\le e(u)(y)\le\eta
\qquad(y\in\partial B_{S_\eta}(o)).
\end{equation}
Since $\Delta e(u)\ge0$, the maximum principle on $\overline B_{S_\eta}(o)$ yields
\begin{equation}\label{ch12:equation:parameter_dichotomy_maximum_eta}
0\le e(u)(z)
\le\max_{\partial B_{S_\eta}(o)}e(u)\le\eta .
\end{equation}
Letting $\eta\downarrow0$ proves $e(u)(z)=0$ for every $z$, and hence
\begin{equation}\label{ch12:equation:parameter_dichotomy_du_vanishes}
|du|^2=2e(u)=0
\qquad\text{on }M.
\end{equation}
Connectedness again yields constancy, proving part (2).

For part (3), specialize Theorem~\ref{ch12:theorem:high_dim_nonconstant_stable_harmonic_map_counterexample} to
\begin{equation}\label{ch12:equation:parameter_dichotomy_cylinder_choice}
M=\mathbb R\times\mathbb S^{m-1},
\qquad N=\mathbb S^1,
\qquad u(t,\theta)=[t].
\end{equation}
That theorem yields a nonconstant smooth vector-section stable harmonic map with
\begin{equation}\label{ch12:equation:parameter_dichotomy_cylinder_geometry}
\operatorname{Ric}_M\ge0,
\qquad K_N=0,
\qquad |du|^2=1 .
\end{equation}
Its explicit volume estimate supplies
\begin{equation}\label{ch12:equation:parameter_dichotomy_q_one}
\operatorname{Vol}B_R(o)\ge|\mathbb S^{m-1}|R
\qquad(R\ge2D),
\qquad q=1,
\qquad \nu=|\mathbb S^{m-1}| .
\end{equation}
For every $\delta>1/2$, the same theorem yields
\begin{equation}\label{ch12:equation:parameter_dichotomy_supercritical_cylinder}
W_\delta(u)<+\infty,
\qquad 2\delta>1=q,
\qquad T_\rho\asymp\rho^{1-2\delta}.
\end{equation}
More explicitly, its scaled-tail estimates provide $0<c_1\le c_2<+\infty$ such that
\begin{equation}\label{ch12:equation:parameter_dichotomy_scaled_tail_bounds}
c_1\le\rho^{2\delta-1}T_\rho
=\rho^{2\delta-q}T_\rho\le c_2
\end{equation}
for every sufficiently large $\rho$. If the additional hypothesis in part (2) were true, then
\begin{equation}\label{ch12:equation:parameter_dichotomy_false_little_o}
T_\rho=o(\rho^{q-2\delta})=o(\rho^{1-2\delta})
\quad\Longrightarrow\quad
\rho^{2\delta-1}T_\rho\longrightarrow0 .
\end{equation}
This contradicts the lower bound $\rho^{2\delta-1}T_\rho\ge c_1>0$ in \eqref{ch12:equation:parameter_dichotomy_scaled_tail_bounds}. Thus finite $W_\delta$ alone leaves the additional tail condition unfulfilled, and the supercritical constancy conclusion cannot be drawn without that hypothesis.

Finally, at $2\delta=q=1$ one has $\delta=1/2$, and Theorem~\ref{ch12:theorem:high_dim_nonconstant_stable_harmonic_map_counterexample} yields
\begin{equation}\label{ch12:equation:parameter_dichotomy_endpoint_infinite}
W_{1/2}(u)=+\infty
\end{equation}
with logarithmic divergence. Hence this nonconstant example does not violate the critical-exponent constancy theorem: its finite weighted-energy range begins strictly above the critical endpoint.
\end{proof}

\section{Splitting Rigidity and Scale-Exact Weighted Energy}\label{ch12:section:unitspeed_splitting_weighted}

The three lemmas below separate the differential rigidity, the metric splitting, and the integral factorization. The subsequent proposition treats the compact cross-section, where the tail constant becomes explicit.

\begin{lemma}\label{ch12:lemma:unitspeed_parallel_lift}
Under the differential hypotheses of Theorem~\ref{ch12:theorem:unitspeed_circle_splitting_weighted}, the lift $v$ is harmonic, $|dv|=1$, and
\[
\nabla^2v=0,
\qquad \operatorname{Ric}_M(\nabla v,\nabla v)=0 .
\]
Every integral curve of $\nabla v$ is a complete geodesic line. Furthermore, $u$ is vector-section stable.
\end{lemma}
\begin{proof}
Our argument begins with the flat-target tension equation. Because $\mathbb S^1$ is flat, the tension field of $u=[v]$ is $d\gamma(\Delta v)$, where $\gamma(t)=[t]$ is the unit-speed covering geodesic. Thus harmonicity of $u$ is equivalent to $\Delta v=0$. Since $\gamma$ is unit speed, $|dv|=|du|=1$.

The Bochner formula for a harmonic function is the scalar specialization of the harmonic-map Bochner identity developed by Eells--Sampson \cite[Section~3, formula~(16)]{ch12:EellsSampson1964}. It can also be verified directly by differentiating $|dv|^2$ twice and commuting covariant derivatives:
\begin{equation}\label{ch12:equation:unitspeed_scalar_bochner}
0=\frac12\Delta|dv|^2
=|\nabla^2v|^2+\langle\nabla v,\nabla\Delta v\rangle
+\operatorname{Ric}_M(\nabla v,\nabla v)
=|\nabla^2v|^2+\operatorname{Ric}_M(\nabla v,\nabla v).
\end{equation}
Both terms on the right are nonnegative. Consequently,
\begin{equation}\label{ch12:equation:unitspeed_hessian_ricci_vanish}
|\nabla^2v|^2=0,
\qquad \operatorname{Ric}_M(\nabla v,\nabla v)=0,
\qquad \nabla_{\!\nabla v}\nabla v=0 .
\end{equation}
Thus integral curves of $\nabla v$ are geodesics.

Let $\gamma:(a,b)\to M$ be a maximal integral curve with $\gamma(0)=x$. Since $\gamma'(t)=\nabla v_{\gamma(t)}$, the following holds:
\begin{equation}\label{ch12:equation:unitspeed_flow_affine_lift}
\frac{d}{dt}v(\gamma(t))
=dv_{\gamma(t)}(\nabla v_{\gamma(t)})=|dv_{\gamma(t)}|^2=1,
\end{equation}
and hence $v(\gamma(t))=v(x)+t$. Because $|dv|=1$, the lift $v$ is $1$-Lipschitz along every unit-speed curve. For every $s<t$ in the maximal interval, one has:
\begin{equation}\label{ch12:equation:unitspeed_line_lower_distance}
t-s=v(\gamma(t))-v(\gamma(s))
\le d_g(\gamma(t),\gamma(s))
\le\operatorname{Length}(\gamma|_{[s,t]})=t-s .
\end{equation}
Equality therefore holds throughout. If $b<+\infty$, then $\gamma(t)$ is Cauchy as $t\uparrow b$; completeness yields a limiting point, and the geodesic extension theorem extends $\gamma$ past $b$, contradicting maximality. The same argument applies at the left endpoint. Thus $(a,b)=\mathbb R$ and $\gamma$ is a line by \eqref{ch12:equation:unitspeed_line_lower_distance}.

For stability, let $\gamma(t)=[t]$ and let $E(x):=\gamma'(v(x))$ be the parallel unit section of $u^*T\mathbb S^1$. Every compactly supported smooth section is $V=fE$ with $f\in C_c^\infty(M)$. Such a section is represented by the exact circle variation
\begin{equation}\label{ch12:equation:unitspeed_stability_circle_variation}
u_s(x):=[v(x)+sf(x)]=\gamma(v(x)+sf(x)),
\qquad u_0=u,
\qquad \left.\partial_su_s\right|_{s=0}=fE .
\end{equation}
Since $\gamma$ is a unit-speed covering geodesic and $E$ is parallel, the squared differential expands as follows for every $s$:
\begin{equation}\label{ch12:equation:unitspeed_stability_variation_differential}
|du_s|^2=|d(v+sf)|^2
=|dv|^2+2s\langle\nabla v,\nabla f\rangle+s^2|df|^2 .
\end{equation}
Let $\Omega$ be a bounded smooth domain containing $\operatorname{supp}f$, and write $\mathcal E_\Omega(w)=\tfrac12\int_\Omega|dw|^2dV$. Since $u_s=u$ outside $\Omega$, the energy difference is finite and has the exact expansion
\begin{equation}\label{ch12:equation:unitspeed_stability_energy_expansion}
\begin{aligned}
\mathcal E_\Omega(u_s)-\mathcal E_\Omega(u)
&=s\int_M\langle\nabla v,\nabla f\rangle dV
+\frac{s^2}{2}\int_M|df|^2dV\\
&=\frac{s^2}{2}\int_M|df|^2dV ,
\end{aligned}
\end{equation}
where harmonicity of $v$ and compact support of $f$ make the first-order term vanish after integration by parts. Equivalently, the second difference quotient satisfies
\begin{equation}\label{ch12:equation:unitspeed_stability_second_difference}
\frac{\mathcal E_\Omega(u_s)+\mathcal E_\Omega(u_{-s})-2\mathcal E_\Omega(u)}{s^2}
=\int_M|df|^2dV\qquad(s\ne0).
\end{equation}
Differentiation twice at $s=0$ therefore yields
\begin{equation}\label{ch12:equation:unitspeed_stability_form}
Q_u(V,V)=\int_M|\nabla V|^2dV
=\int_M|df|^2dV\ge0 .
\end{equation}
The target curvature vanishes; consequently, there is no additional curvature term in the second variation formula. This proves vector-section stability.
\end{proof}

\begin{lemma}\label{ch12:lemma:unitspeed_metric_splitting}
Under the conclusions of Lemma~\ref{ch12:lemma:unitspeed_parallel_lift}, there are a complete $(m-1)$-dimensional Riemannian manifold $(\Sigma,g_\Sigma)$ with $\operatorname{Ric}_\Sigma\ge0$ and an isometry $\iota:\mathbb R\times\Sigma\to M$ such that, after replacing $t$ by $-t$ if necessary, the following holds:
\[
v(\iota(t,\sigma))=t+c,
\qquad u(\iota(t,\sigma))=[t+c].
\]
If $o=\iota(0,\sigma_0)$ and $s(\sigma)=d_\Sigma(\sigma_0,\sigma)$, then
\[
r(\iota(t,\sigma))^2=t^2+s(\sigma)^2 .
\]
\end{lemma}
\begin{proof}
Put $X=\nabla v$. Lemma~\ref{ch12:lemma:unitspeed_parallel_lift} shows that $X$ is a complete parallel unit vector field and that every one of its integral curves is a line. In particular, the line hypothesis of the Cheeger--Gromoll splitting theorem \cite[Theorem~2, p.~120]{ch12:CheegerGromoll1971} is satisfied. The assertion of that theorem alone, however, does not say that its real coordinate is $v$; an arbitrarily chosen splitting could have a different real direction. The required coordinate identification is therefore constructed from $X$ itself.

For this purpose, we let $\Phi_t$ denote the global flow of $X$, and set $\Sigma=v^{-1}(0)$ with its induced Riemannian metric $g_\Sigma$. Since $dv(X)=1$, zero is a regular value of $v$; consequently, $\Sigma$ is a smooth embedded hypersurface. Define
\begin{equation}\label{ch12:equation:unitspeed_flow_map_definition}
F:\mathbb R\times\Sigma\longrightarrow M,
\qquad F(t,\sigma)=\Phi_t(\sigma).
\end{equation}
The affine identity along the flow in Lemma~\ref{ch12:lemma:unitspeed_parallel_lift} and $v(\sigma)=0$ give
\begin{equation}\label{ch12:equation:unitspeed_flow_v_level}
v(F(t,\sigma))=t,
\qquad v(\Phi_{-v(x)}(x))=0
\qquad(x\in M).
\end{equation}
Consequently, $F$ has the explicit inverse
\begin{equation}\label{ch12:equation:unitspeed_flow_inverse}
F^{-1}(x)=\bigl(v(x),\Phi_{-v(x)}(x)\bigr),
\end{equation}
and hence is a smooth bijection. The explicit inverse is also smooth because $v$ and the global flow are smooth; thus $F$ is a diffeomorphism. In particular, nonemptiness and connectedness of $M$ imply that $\Sigma$ is nonempty and connected.

It remains to prove that $F$ preserves the product metric. For a fixed $\sigma\in\Sigma$ and $Y,Z\in T_\sigma\Sigma$, write
\begin{equation}\label{ch12:equation:unitspeed_flow_transported_vectors}
Y(t)=d\Phi_t(Y),
\qquad Z(t)=d\Phi_t(Z),
\qquad \partial_tF_{(t,\sigma)}=X_{F(t,\sigma)}.
\end{equation}
Flow pushforward satisfies $[X,Y(t)]=[X,Z(t)]=0$. Using the vanishing Hessian and the symmetry $\nabla^2v(Y,Z)=\nabla^2v(Z,Y)$, we obtain
\begin{equation}\label{ch12:equation:unitspeed_flow_inner_product_derivative}
\begin{aligned}
\frac{d}{dt}\langle Y(t),Z(t)\rangle
&=\langle\nabla_XY(t),Z(t)\rangle
+\langle Y(t),\nabla_XZ(t)\rangle\\
&=\langle\nabla_{Y(t)}X,Z(t)\rangle
+\langle Y(t),\nabla_{Z(t)}X\rangle\\
&=\nabla^2v(Y(t),Z(t))+\nabla^2v(Z(t),Y(t))=0 .
\end{aligned}
\end{equation}
In parallel, the identities $|X|=1$ and $\nabla X=0$ imply
\begin{equation}\label{ch12:equation:unitspeed_flow_normal_derivative}
\frac{d}{dt}\langle Y(t),X\rangle
=\langle\nabla_{Y(t)}X,X\rangle=0,
\qquad
\langle dF(\partial_t),dF(\partial_t)\rangle=1 .
\end{equation}
At $t=0$, $\langle Y(0),Z(0)\rangle=g_\Sigma(Y,Z)$ and $\langle Y(0),X\rangle=0$. Integration of the preceding two identities therefore yields, for all $t$, the following:
\begin{equation}\label{ch12:equation:unitspeed_flow_metric_preservation}
F^*g=dt^2+g_\Sigma .
\end{equation}
Thus $F$ is a Riemannian isometry, with the distance identity
\begin{equation}\label{ch12:equation:unitspeed_flow_distance_isometry}
d_g(F(t,\sigma),F(t',\sigma'))
^2=(t-t')^2+d_\Sigma(\sigma,\sigma')^2 .
\end{equation}
Indeed, let $\beta(s)=(\beta_{\mathbb R}(s),\beta_\Sigma(s))$ be any product curve joining $(t,\sigma)$ to $(t',\sigma')$. The vector Minkowski inequality yields
\begin{equation}\label{ch12:equation:unitspeed_product_curve_length_lower}
\begin{aligned}
\operatorname{Length}\beta
&=\int\sqrt{|\beta_{\mathbb R}'(s)|^2+|\beta_\Sigma'(s)|^2}ds\\
&\ge\left[\left(\int|\beta_{\mathbb R}'(s)|ds\right)^2
+\left(\int|\beta_\Sigma'(s)|ds\right)^2\right]^{1/2}\\
&\ge\sqrt{(t-t')^2+d_\Sigma(\sigma,\sigma')^2}.
\end{aligned}
\end{equation}
For the reverse inequality, fix $\varepsilon>0$ and take a rectifiable curve $c_\Sigma$ from $\sigma$ to $\sigma'$ with $\operatorname{Length}c_\Sigma\le d_\Sigma(\sigma,\sigma')+\varepsilon$. Write $L_\Sigma=\operatorname{Length}c_\Sigma$. Reparametrize $c_\Sigma$ by arclength on $s\in[0,1]$, so that $|c_\Sigma'(s)|=L_\Sigma$ for almost every $s$; this reparametrization changes neither its endpoints nor its length. On the same parameter interval, define $c_{\mathbb R}(s)=t+s(t'-t)$. The product speed is then constant almost everywhere:
\begin{equation}\label{ch12:equation:unitspeed_product_curve_speed_constant}
\begin{aligned}
\left|\frac{d}{ds}(c_{\mathbb R},c_\Sigma)(s)\right|
&=\sqrt{|t'-t|^2+|c_\Sigma'(s)|^2}\\
&=\sqrt{(t-t')^2+L_\Sigma^2}
\qquad\text{for almost every }s\in[0,1].
\end{aligned}
\end{equation}
Integration of this identity yields the required upper bound:
\begin{equation}\label{ch12:equation:unitspeed_product_curve_length_upper}
\begin{aligned}
\operatorname{Length}(c_{\mathbb R},c_\Sigma)
&=\int_0^1\sqrt{(t-t')^2+L_\Sigma^2}\,ds
=\sqrt{(t-t')^2+L_\Sigma^2}\\
&\le\sqrt{(t-t')^2+(d_\Sigma(\sigma,\sigma')+\varepsilon)^2}.
\end{aligned}
\end{equation}
Letting $\varepsilon\downarrow0$ yields the reverse distance inequality without assuming that $\Sigma$ is already complete.
Since $F$ preserves lengths of all curves and is bijective, these two estimates prove the distance formula. To verify completeness of $\Sigma$, let $\sigma_j$ be Cauchy in $\Sigma$. Then $(0,\sigma_j)$ is Cauchy in the product and $F(0,\sigma_j)$ is Cauchy in $M$. Its limit is $F(t,\sigma)$ for some $(t,\sigma)$, and the distance formula yields
\begin{equation}\label{ch12:equation:unitspeed_product_completeness_limit}
(t-0)^2+d_\Sigma(\sigma,\sigma_j)^2
=d_g(F(t,\sigma),F(0,\sigma_j))^2\longrightarrow0 .
\end{equation}
Hence $t=0$ and $\sigma_j\to\sigma$ in $\Sigma$. Thus $\Sigma$ is complete.

The product curvature formula now yields, for $Y,Z\in T\Sigma$, the following:
\begin{equation}\label{ch12:equation:unitspeed_product_ricci}
\operatorname{Ric}_M(\partial_t,\partial_t)=0,
\qquad
\operatorname{Ric}_M(\partial_t,Y)=0,
\qquad
\operatorname{Ric}_M(Y,Z)=\operatorname{Ric}_\Sigma(Y,Z).
\end{equation}
Consequently, $\operatorname{Ric}_\Sigma\ge0$. After reversing $t$ if necessary and translating it by $v(o)$, put $\iota(t,\sigma)=F(t+v(o),\sigma)$. Then
\begin{equation}\label{ch12:equation:unitspeed_v_coordinate}
v(\iota(t,\sigma))=t+v(o),
\qquad u(\iota(t,\sigma))=[t+v(o)],
\qquad o=\iota(0,\sigma_0)
\end{equation}
for some $\sigma_0\in\Sigma$. Finally, applying \eqref{ch12:equation:unitspeed_flow_distance_isometry} with $s(\sigma)=d_\Sigma(\sigma_0,\sigma)$ yields
\begin{equation}\label{ch12:equation:unitspeed_product_distance_final}
r(\iota(t,\sigma))^2=d_g(o,\iota(t,\sigma))^2=t^2+s(\sigma)^2 .
\end{equation}
This proves both the coordinate form of the map and the exact distance formula.
\end{proof}

\begin{lemma}\label{ch12:lemma:unitspeed_weighted_factorization}
Let $M=\mathbb R\times\Sigma$, $r(t,\sigma)^2=t^2+s(\sigma)^2$, and $u(t,\sigma)=[t+c]$. For every $\delta\ge0$, Tonelli's theorem yields
\[
W_\delta(u)=\int_\Sigma\int_{\mathbb R}
(1+s(\sigma)^2+t^2)^{-\delta}dt\,dV_\Sigma(\sigma).
\]
If $0\le\delta\le1/2$, then $W_\delta(u)=+\infty$. If $\delta>1/2$, then
\[
I_\delta=\int_{\mathbb R}(1+t^2)^{-\delta}dt
=\frac{\sqrt\pi\,\Gamma(\delta-\tfrac12)}{\Gamma(\delta)}<+\infty ,
\]
and
\[
W_\delta(u)=I_\delta\int_\Sigma(1+s(\sigma)^2)^{(1-2\delta)/2}dV_\Sigma(\sigma),
\]
with the product interpreted in $[0,+\infty]$. In particular, finite $W_\delta(u)$ forces $\delta>1/2$ and finiteness of the angular integral.
\end{lemma}
\begin{proof}
Since $|du|^2=1$, the formula before the lemma is immediate from the product volume element $dt\,dV_\Sigma$ and Tonelli's theorem for the nonnegative integrand. Fix $\sigma$ and write $s=s(\sigma)$. For $t\ge1+s$, one has $1+s^2+t^2\le3t^2$, whereas $1+s^2+t^2\ge t^2$ for every $t$. Hence, when $\delta\le1/2$, one has:
\begin{equation}\label{ch12:equation:unitspeed_inner_integral_diverges}
\int_0^\infty(1+s^2+t^2)^{-\delta}dt
\ge3^{-\delta}\int_{1+s}^\infty t^{-2\delta}dt=+\infty .
\end{equation}
The real-line inner integral is therefore infinite for every $\sigma$ whenever $\delta\le1/2$, and Tonelli's theorem yields $W_\delta(u)=+\infty$.

Now suppose $\delta>1/2$. Put $b_s=\sqrt{1+s^2}$ and substitute $t=b_s\xi$, $dt=b_s\,d\xi$. Then
\begin{equation}\label{ch12:equation:unitspeed_inner_scaling}
\begin{aligned}
\int_{\mathbb R}(1+s^2+t^2)^{-\delta}dt
&=\int_{\mathbb R}b_s^{-2\delta}(1+\xi^2)^{-\delta}b_s\,d\xi\\
&=b_s^{1-2\delta}I_\delta
=(1+s^2)^{(1-2\delta)/2}I_\delta .
\end{aligned}
\end{equation}
Moreover, we have:
\begin{equation}\label{ch12:equation:unitspeed_Idelta_finite}
I_\delta\le2+2\int_1^\infty t^{-2\delta}dt
=2+\frac2{2\delta-1}<+\infty .
\end{equation}
To evaluate $I_\delta$ exactly, use evenness and substitute $u=(1+t^2)^{-1}$. Then $t=\sqrt{u^{-1}-1}$ and $dt=-\frac12u^{-3/2}(1-u)^{-1/2}du$; consequently, the Beta integral and $\Gamma(\tfrac12)=\sqrt\pi$ give
\begin{equation}\label{ch12:equation:unitspeed_Idelta_beta}
\begin{aligned}
I_\delta
&=2\int_0^\infty(1+t^2)^{-\delta}dt
=\int_0^1u^{\delta-3/2}(1-u)^{-1/2}du\\
&=B\bigl(\delta-\tfrac12,\tfrac12\bigr)
=\frac{\Gamma(\delta-\tfrac12)\Gamma(\tfrac12)}{\Gamma(\delta)}
=\frac{\sqrt\pi\,\Gamma(\delta-\tfrac12)}{\Gamma(\delta)} .
\end{aligned}
\end{equation}
Integrating \eqref{ch12:equation:unitspeed_inner_scaling} over $\Sigma$ with Tonelli's theorem proves the exact factorization. If $W_\delta(u)<+\infty$, the preceding two cases exclude $\delta\le1/2$ and show that both factors in the $\delta>1/2$ formula must be finite.
\end{proof}

\begin{theorem}\label{ch12:proposition:unitspeed_compact_tail}
Retain the product hypotheses of Lemma~\ref{ch12:lemma:unitspeed_weighted_factorization}, assume in addition that $\Sigma$ is compact, and put $D=\operatorname{diam}\Sigma$, $A_\Sigma=\operatorname{Vol}\Sigma$. Then $\int_M|du|^2dV=+\infty$ and
\[
2(R-D)A_\Sigma\le\operatorname{Vol}B_R(o)\le2RA_\Sigma
\qquad(R>D).
\]
Consequently, in particular $\operatorname{Vol}B_R(o)\ge A_\Sigma R$ for $R\ge2D$. If $\delta>1/2$ and $T_\rho=\int_{\{r>\rho/2\}}(1+r^2)^{-\delta}dV$, define
\[
C_{\delta,D}:=
\frac{(\delta-\tfrac12)(\tfrac43)^{\delta+1/2}D^2}{2\delta-1}
+\frac{\delta}{2\delta+1}
\left(\frac{2\sqrt{1+D^2}}{\sqrt3}\right)^{2\delta+1}.
\]
Set $a=\rho/2>2D$. The tail expansion then reads
\[
\left|T_\rho-\frac{2A_\Sigma}{2\delta-1}a^{1-2\delta}\right|
\le2A_\Sigma C_{\delta,D}a^{-2\delta-1}.
\]
Equivalently, the expansion has the asymptotic form
\[
T_\rho=\frac{2A_\Sigma}{2\delta-1}(\rho/2)^{1-2\delta}
+O(\rho^{-2\delta-1}),
\qquad
\lim_{\rho\to\infty}\rho^{2\delta-1}T_\rho
=\frac{2^{2\delta}A_\Sigma}{2\delta-1}.
\]
More precisely, with $\mathcal S_2:=\int_\Sigma s(\sigma)^2dV_\Sigma(\sigma)$, the second-order asymptotic is
\[
T_\rho=\frac{2A_\Sigma}{2\delta-1}a^{1-2\delta}
+\left[\mathcal S_2-\frac{2\delta}{2\delta+1}
(A_\Sigma+\mathcal S_2)\right]a^{-2\delta-1}
+O(a^{-2\delta-3}),
\qquad a=\rho/2\to\infty .
\]
\end{theorem}
\begin{proof}
The distance formula yields $ |t|\le r(t,\sigma)\le|t|+D$. Therefore, for $R>D$, one has:
\begin{equation}\label{ch12:equation:unitspeed_compact_ball_inclusions}
(-R+D,R-D)\times\Sigma
\subset B_R(o)\subset(-R,R)\times\Sigma .
\end{equation}
Integration proves the two-sided volume bound. If $R\ge2D$, then $R-D\ge R/2$ and the lower bound becomes $A_\Sigma R$. The total energy is infinite because, for every fixed $\sigma$, the following holds:
\begin{equation}\label{ch12:equation:unitspeed_total_energy_inner}
\int_{\mathbb R}|du(t,\sigma)|^2dt=\int_{\mathbb R}1\,dt=+\infty ,
\end{equation}
and Tonelli's theorem applies again.

For the tail, first establish a two-sided scalar estimate. For every $t>0$, the upper bound $(1+t^2)^{-\delta}\le t^{-2\delta}$ is immediate, while convexity of $\xi\mapsto(1+\xi)^{-\delta}$ yields $(1+\xi)^{-\delta}\ge1-\delta\xi$. Taking $\xi=t^{-2}$ therefore yields
\begin{equation}\label{ch12:equation:unitspeed_scalar_tail_pointwise}
t^{-2\delta}-\delta t^{-2\delta-2}
\le(1+t^2)^{-\delta}\le t^{-2\delta}.
\end{equation}
For every $X>0$, integration over $[X,\infty)$ yields the explicit two-sided tail bound
\begin{equation}\label{ch12:equation:unitspeed_scalar_tail_expansion}
\frac{X^{1-2\delta}}{2\delta-1}
-\frac{\delta X^{-2\delta-1}}{2\delta+1}
\le\int_X^\infty(1+\xi^2)^{-\delta}d\xi
\le\frac{X^{1-2\delta}}{2\delta-1}.
\end{equation}
Both integrals converge because $\delta>1/2$.

Set $a=\rho/2$ and assume $a>2D$. Since $r(t,\sigma)>a$ exactly when $t^2+s(\sigma)^2>a^2$, evenness in $t$ yields
\begin{equation}\label{ch12:equation:unitspeed_compact_T_exact}
T_\rho=2\int_\Sigma\int_{\sqrt{a^2-s(\sigma)^2}}^\infty
(1+s(\sigma)^2+t^2)^{-\delta}dt\,dV_\Sigma(\sigma).
\end{equation}
Fix $\sigma$, abbreviate $s=s(\sigma)$, and define
\begin{equation}\label{ch12:equation:unitspeed_compact_tail_variables}
t_0(s)=\sqrt{a^2-s^2},
\qquad b_s=\sqrt{1+s^2},
\qquad X_s=\frac{t_0(s)}{b_s}.
\end{equation}
The substitution $t=b_s\xi$ produces
\begin{equation}\label{ch12:equation:unitspeed_compact_inner_rescaled}
\mathcal J_s:=\int_{t_0(s)}^\infty(1+s^2+t^2)^{-\delta}dt
=b_s^{1-2\delta}\int_{X_s}^\infty(1+\xi^2)^{-\delta}d\xi .
\end{equation}
Put
\begin{equation}\label{ch12:equation:unitspeed_compact_error_parameters}
\kappa=\delta-\frac12>0,
\qquad B_D=\sqrt{1+D^2},
\qquad C_\delta=\kappa\left(\frac43\right)^{\kappa+1}.
\end{equation}
Because $0\le s\le D<a/2$, one has $s^2/a^2<1/4$ and hence
\begin{equation}\label{ch12:equation:unitspeed_compact_X_lower_bound}
t_0(s)\ge\frac{\sqrt3}{2}a,
\qquad 1\le b_s\le B_D,
\qquad X_s\ge\frac{\sqrt3}{2B_D}a .
\end{equation}
Also $b_s^{1-2\delta}\le1$. Substituting \eqref{ch12:equation:unitspeed_scalar_tail_expansion} into \eqref{ch12:equation:unitspeed_compact_inner_rescaled} and using $b_s^{1-2\delta}X_s^{1-2\delta}=t_0(s)^{1-2\delta}$ therefore give
\begin{equation}\label{ch12:equation:unitspeed_compact_inner_expansion}
-\frac{\delta}{2\delta+1}
\left(\frac{2B_D}{\sqrt3}\right)^{2\delta+1}a^{-2\delta-1}
\le\mathcal J_s-\frac{t_0(s)^{1-2\delta}}{2\delta-1}
\le0 .
\end{equation}
The negative sign on the left is exactly the integrated convexity remainder in \eqref{ch12:equation:unitspeed_scalar_tail_expansion}; no absolute-value constant depending on $\sigma$ has been introduced.

It remains to compare $t_0(s)^{1-2\delta}$ with $a^{1-2\delta}$. Because $1-2\delta=-2\kappa$, the comparison begins with the identity
\begin{equation}\label{ch12:equation:unitspeed_compact_t0_power_identity}
t_0(s)^{1-2\delta}
=a^{1-2\delta}\left(1-\frac{s^2}{a^2}\right)^{-\kappa}.
\end{equation}
For $\kappa>0$, the function $z\mapsto(1-z)^{-\kappa}$ is convex on $[0,1/4]$, and its derivative at $z=1/4$ is $\kappa(4/3)^{\kappa+1}$. The tangent lower bound and the secant upper bound consequently give
\begin{equation}\label{ch12:equation:unitspeed_compact_convex_power_bounds}
1+\kappa z\le(1-z)^{-\kappa}
\le1+\kappa\left(\frac43\right)^{\kappa+1}z
=1+C_\delta z
\qquad(0\le z\le1/4).
\end{equation}
Taking $z=s^2/a^2$ and using $0\le s\le D$ yield
\begin{equation}\label{ch12:equation:unitspeed_compact_t0_expansion}
a^{1-2\delta}
\le t_0(s)^{1-2\delta}
\le a^{1-2\delta}+C_\delta D^2a^{-2\delta-1}.
\end{equation}
Combining \eqref{ch12:equation:unitspeed_compact_inner_expansion} and \eqref{ch12:equation:unitspeed_compact_t0_expansion} produces the two-sided inner estimate
\begin{equation}\label{ch12:equation:unitspeed_compact_inner_absolute_error}
\left|\mathcal J_s-\frac{a^{1-2\delta}}{2\delta-1}\right|
\le\left[
\frac{C_\delta D^2}{2\delta-1}
+\frac{\delta}{2\delta+1}
\left(\frac{2B_D}{\sqrt3}\right)^{2\delta+1}
\right]a^{-2\delta-1}
=C_{\delta,D}a^{-2\delta-1}.
\end{equation}
This estimate is uniform in $\sigma$. Integration over $\Sigma$, using \eqref{ch12:equation:unitspeed_compact_T_exact}, therefore yields
\begin{equation}\label{ch12:equation:unitspeed_compact_T_a_expansion}
\left|T_\rho-\frac{2A_\Sigma}{2\delta-1}a^{1-2\delta}\right|
\le2A_\Sigma C_{\delta,D}a^{-2\delta-1},
\end{equation}
which is the explicit error bound in the proposition. With $C_{\delta,D}$ fixed, this estimate takes the asymptotic form
\begin{equation}\label{ch12:equation:unitspeed_compact_T_big_o_conclusion}
T_\rho=\frac{2A_\Sigma}{2\delta-1}a^{1-2\delta}
+O(a^{-2\delta-1}).
\end{equation}
The preceding estimates also yield the second-order coefficient. For $X\to\infty$, the binomial expansion
\begin{equation}\label{ch12:equation:unitspeed_second_order_binomial}
(1+\xi^{-2})^{-\delta}
=1-\delta\xi^{-2}
+\frac{\delta(\delta+1)}2\xi^{-4}
+O(\xi^{-6})
\end{equation}
is uniform on every interval bounded away from zero. Multiplication by $\xi^{-2\delta}$ and integration over $[X,\infty)$ give
\begin{equation}\label{ch12:equation:unitspeed_second_order_scalar_tail}
\int_X^\infty(1+\xi^2)^{-\delta}d\xi
=\frac{X^{1-2\delta}}{2\delta-1}
-\frac{\delta X^{-2\delta-1}}{2\delta+1}
+\frac{\delta(\delta+1)X^{-2\delta-3}}{2(2\delta+3)}
+O(X^{-2\delta-5}).
\end{equation}
After multiplication by $b_s^{1-2\delta}$, the first three terms become
\begin{equation}\label{ch12:equation:unitspeed_second_order_inner_raw}
\mathcal J_s
=\frac{t_0(s)^{1-2\delta}}{2\delta-1}
-\frac{\delta(1+s^2)t_0(s)^{-2\delta-1}}{2\delta+1}
+O(a^{-2\delta-3}),
\end{equation}
because $b_s^2=1+s^2$, $X_s\asymp a$, and the next term contains $b_s^4t_0(s)^{-2\delta-3}$. All errors are uniform for $0\le s\le D$.

For the angular expansion, write $z=s^2/a^2$ and use
\begin{equation}\label{ch12:equation:unitspeed_second_order_angular_expansions}
\begin{aligned}
t_0(s)^{1-2\delta}
&=a^{1-2\delta}(1-z)^{-\kappa}
=a^{1-2\delta}\bigl(1+\kappa z+O(z^2)\bigr),\\
t_0(s)^{-2\delta-1}
&=a^{-2\delta-1}(1-z)^{-\delta-1/2}
=a^{-2\delta-1}\bigl(1+O(z)\bigr).
\end{aligned}
\end{equation}
Since $\kappa/(2\delta-1)=1/2$, substitution into \eqref{ch12:equation:unitspeed_second_order_inner_raw} yields
\begin{equation}\label{ch12:equation:unitspeed_second_order_inner_expanded}
\mathcal J_s
=\frac{a^{1-2\delta}}{2\delta-1}
+\left[\frac{s^2}{2}
-\frac{\delta(1+s^2)}{2\delta+1}\right]a^{-2\delta-1}
+O(a^{-2\delta-3}).
\end{equation}
Multiplying by $2$, integrating over $\Sigma$, and using $\int_\Sigma1\,dV_\Sigma=A_\Sigma$ and $\int_\Sigma s^2dV_\Sigma=\mathcal S_2$ therefore give
\begin{equation}\label{ch12:equation:unitspeed_second_order_integrated_coefficient}
\begin{aligned}
T_\rho
={}&\frac{2A_\Sigma}{2\delta-1}a^{1-2\delta}\\
&+\left[\mathcal S_2-\frac{2\delta}{2\delta+1}
(A_\Sigma+\mathcal S_2)\right]a^{-2\delta-1}
+O(a^{-2\delta-3}),
\end{aligned}
\end{equation}
which is the second-order formula in the proposition. Replacing $a$ by $\rho/2$ and multiplying by $\rho^{2\delta-1}$ give
\begin{equation}\label{ch12:equation:unitspeed_compact_T_limit}
\rho^{2\delta-1}T_\rho
=\frac{2^{2\delta}A_\Sigma}{2\delta-1}+O(\rho^{-2})
\longrightarrow\frac{2^{2\delta}A_\Sigma}{2\delta-1}.
\end{equation}
\end{proof}

\begin{proof}[Proof of Theorem~\ref{ch12:theorem:unitspeed_circle_splitting_weighted}]
We begin by writing $X=\nabla v$. Lemma~\ref{ch12:lemma:unitspeed_parallel_lift} first yields the two scalar identities
\begin{equation}\label{ch12:equation:unitspeed_main_lift_identities}
\Delta v=0,
\qquad |dv|^2=|X|^2=1,
\end{equation}
and substitution into the Bochner formula yields
\begin{equation}\label{ch12:equation:unitspeed_main_bochner_input}
0=\frac12\Delta|dv|^2
=|\nabla X|^2+\operatorname{Ric}_M(X,X).
\end{equation}
Since both summands are nonnegative, this and Lemma~\ref{ch12:lemma:unitspeed_parallel_lift} imply
\begin{equation}\label{ch12:equation:unitspeed_main_parallel_conclusion}
\nabla^2v=\nabla X=0,
\qquad \operatorname{Ric}_M(X,X)=0,
\qquad \nabla_XX=0 .
\end{equation}
For $V=fE$, where $E=\gamma'(v)$ is the parallel unit section of $u^*T\mathbb S^1$ and $f\in C_c^\infty(M)$, the same lemma yields the stability inequality in the explicit form
\begin{equation}\label{ch12:equation:unitspeed_main_stability_input}
Q_u(V,V)=\int_M|\nabla(fE)|^2dV
=\int_M|df|^2dV\ge0 .
\end{equation}

Let $F(t,\sigma)=\Phi_t(\sigma)$ be the gradient-flow map constructed in Lemma~\ref{ch12:lemma:unitspeed_metric_splitting}, with $\Sigma=v^{-1}(0)$. The flow identities established there include
\begin{equation}\label{ch12:equation:unitspeed_main_flow_levels}
v(F(t,\sigma))=t,
\qquad F^{-1}(x)=(v(x),\Phi_{-v(x)}x),
\end{equation}
and, for transported tangent vectors $Y(t)=d\Phi_t(Y)$ and $Z(t)=d\Phi_t(Z)$, the following holds:
\begin{equation}\label{ch12:equation:unitspeed_main_flow_metric_derivative}
\frac{d}{dt}\langle Y(t),Z(t)\rangle
=2\nabla^2v(Y(t),Z(t))=0,
\qquad
\frac{d}{dt}\langle Y(t),X\rangle=0 .
\end{equation}
Consequently, $F^*g=dt^2+g_\Sigma$. After translating the real coordinate so that $o=(0,\sigma_0)$, the map and distance therefore have the simultaneous representations
\begin{equation}\label{ch12:equation:unitspeed_main_coordinates}
u(t,\sigma)=[t+c],
\qquad v(t,\sigma)=t+c,
\qquad r(t,\sigma)^2=t^2+s(\sigma)^2,
\end{equation}
where $c=v(o)$ and $s(\sigma)=d_\Sigma(\sigma_0,\sigma)$. The product Ricci identity from Lemma~\ref{ch12:lemma:unitspeed_metric_splitting} also yields
\begin{equation}\label{ch12:equation:unitspeed_main_product_ricci}
\operatorname{Ric}_M(Y,Z)=\operatorname{Ric}_\Sigma(Y,Z)
\qquad(Y,Z\in T\Sigma).
\end{equation}
Consequently, the cross-section has nonnegative Ricci curvature.

With $b_s=\sqrt{1+s^2}$, Lemma~\ref{ch12:lemma:unitspeed_weighted_factorization} and the substitution $t=b_s\xi$ give the pointwise-in-$\sigma$ inner integral
\begin{equation}\label{ch12:equation:unitspeed_main_inner_integral}
\int_{\mathbb R}(1+s^2+t^2)^{-\delta}dt
=b_s^{1-2\delta}I_\delta,
\qquad I_\delta=\int_{\mathbb R}(1+\xi^2)^{-\delta}d\xi .
\end{equation}
For $0\le\delta\le1/2$, the more precise divergence estimate is
\begin{equation}\label{ch12:equation:unitspeed_main_delta_range}
\int_0^\infty(1+s^2+t^2)^{-\delta}dt
\ge3^{-\delta}\int_{1+s}^\infty t^{-2\delta}dt=+\infty ,
\end{equation}
whereas, for $\delta>1/2$, one has:
\begin{equation}\label{ch12:equation:unitspeed_main_Idelta_bound}
0<I_\delta\le2+2\int_1^\infty t^{-2\delta}dt
=2+\frac2{2\delta-1}<+\infty .
\end{equation}
Tonelli's theorem now produces the exact formula
\begin{equation}\label{ch12:equation:unitspeed_main_factorization}
W_\delta(u)=I_\delta\int_\Sigma(1+s^2)^{(1-2\delta)/2}dV_\Sigma .
\end{equation}
The assumed finiteness of $W_\delta(u)$ excludes \eqref{ch12:equation:unitspeed_main_delta_range}; hence $\delta>1/2$, and \eqref{ch12:equation:unitspeed_main_factorization} also shows that the angular factor is finite.

Assume finally that $\Sigma$ is compact, and put $D=\operatorname{diam}\Sigma$ and $A_\Sigma=\operatorname{Vol}\Sigma$. Theorem~\ref{ch12:proposition:unitspeed_compact_tail} yields the ball inclusions
\begin{equation}\label{ch12:equation:unitspeed_main_ball_inclusions}
(-R+D,R-D)\times\Sigma\subset B_R(o)\subset(-R,R)\times\Sigma
\qquad(R>D),
\end{equation}
and hence
\begin{equation}\label{ch12:equation:unitspeed_main_volume_bound}
\operatorname{Vol}B_R(o)\ge2(R-D)A_\Sigma\ge RA_\Sigma
\qquad(R\ge2D).
\end{equation}
Its Tonelli calculation for the unweighted energy yields
\begin{equation}\label{ch12:equation:unitspeed_main_infinite_energy}
\int_M|du|^2dV
=\int_\Sigma\int_{\mathbb R}1\,dt\,dV_\Sigma=+\infty .
\end{equation}
For the weighted tail, set $a=\rho/2$ and suppose $a>2D$. The exact integration domain and the one-dimensional tail expansion combine to give
\begin{equation}\label{ch12:equation:unitspeed_main_tail_exact}
T_\rho=2\int_\Sigma\int_{\sqrt{a^2-s(\sigma)^2}}^\infty
(1+s(\sigma)^2+t^2)^{-\delta}dt\,dV_\Sigma(\sigma)
\end{equation}
and
\begin{equation}\label{ch12:equation:unitspeed_main_tail_expansion}
T_\rho=\frac{2A_\Sigma}{2\delta-1}a^{1-2\delta}
+O(a^{-2\delta-1})
=\frac{2^{2\delta}A_\Sigma}{2\delta-1}\rho^{1-2\delta}
+O(\rho^{-2\delta-1}).
\end{equation}
Multiplication by $\rho^{2\delta-1}$ therefore yields
\begin{equation}\label{ch12:equation:unitspeed_main_tail_limit_final}
\rho^{2\delta-1}T_\rho
=\frac{2^{2\delta}A_\Sigma}{2\delta-1}+O(\rho^{-2})
\longrightarrow\frac{2^{2\delta}A_\Sigma}{2\delta-1}.
\end{equation}
All statements in the theorem have now been obtained from the displayed identities.
\end{proof}

\begin{proof}[Proof of Theorem~\ref{ch12:corollary:unitspeed_compact_section_application}]
Because $\Sigma$ is compact and simply connected, $M=\mathbb R\times\Sigma$ is complete, noncompact, simply connected, and Ricci nonnegative. The global lift $v(t,\sigma)=t$ is smooth, $u=[v]$, and $|du|=|dt|=1$. For every $\delta>1/2$, compactness yields
\begin{equation}\label{ch12:equation:unitspeed_application_angular_finite}
\int_\Sigma(1+s^2)^{(1-2\delta)/2}dV_\Sigma
\le A_\Sigma<+\infty ,
\end{equation}
where the exponent is negative but the factor is bounded between positive constants on $\Sigma$. Lemma~\ref{ch12:lemma:unitspeed_weighted_factorization} therefore yields finite $W_\delta(u)$. Theorem~\ref{ch12:theorem:unitspeed_circle_splitting_weighted} applies and yields stability, the volume bound with $q=1$, and
\begin{equation}\label{ch12:equation:unitspeed_application_scaled_tail}
\rho^{2\delta-1}T_\rho
\longrightarrow\frac{2^{2\delta}A_\Sigma}{2\delta-1}>0 .
\end{equation}
Hence $T_\rho\asymp\rho^{1-2\delta}$. If $T_\rho=o(\rho^{1-2\delta})$, the left side of \eqref{ch12:equation:unitspeed_application_scaled_tail} would tend to zero, a contradiction. Finally, any nonzero sectional curvature of $\Sigma$ yields a nonzero sectional curvature of the product $M$, proving nonflatness of $M$ when $\Sigma$ is nonflat.
\end{proof}

\begin{remark}\label{ch12:section:paper_discussion}
The similarity between Bochner stability and stability of minimal hypersurfaces concerns integral quadratic forms, not a shared dimension threshold. The identity map and the cylinder geodesic show that stable harmonic maps do not inherit the stable minimal-hypersurface critical dimension. Any analogy must therefore be made at the level of test functions and integral identities rather than at the level of dimensional numerology.

For stable minimal hypersurfaces, Schoen--Simon--Yau derive $L^p$ curvature estimates from Simons' identity and obtain total-geodesy under explicit curvature and volume-growth hypotheses; their pointwise estimate requires a simply connected complete ambient manifold of nonpositive curvature and a dimensional restriction \cite[Theorems~1, 2, and~3]{ch08:SchoenSimonYau1975}. Those estimates control the second fundamental form of an immersed hypersurface, whereas our weighted integral controls $|du|^2$ for a harmonic map. Neither theory supplies the other's integrability hypothesis or parameter range.

The Gauss map provides a more specific connection between the two subjects. For a minimal immersion into a sphere, Fischer--Colbrie uses harmonicity of the Gauss map and convexity of a distance function on a suitable region of a Grassmannian to prove total-geodesic rigidity under an explicit normal-plane pinching condition \cite[Corollary~4.3, Lemma~4.4, and Theorem~4.1]{ch12:FischerColbrie1980}. The argument concerns compact minimal submanifolds and a geometrically constrained Gauss image; it does not yield constancy of an arbitrary harmonic map from a complete noncompact domain, and it supplies no estimate for our weighted exterior tail.
\end{remark}

\begin{remark}\label{ch12:subsection:external_analytic_mechanisms}
The regular-ball theorem of Choi uses strict convexity of $1-\cos\rho$ on the target ball and a maximum-principle estimate for the energy density \cite[Theorem on pp.~91--94]{ch12:Choi1982}. This accounts for the radius restriction in that theorem. The present target instead has nonpositive sectional curvature; consequently, the argument uses the Bochner sign without a regular-ball assumption, while weighted integrability and volume growth remain explicit hypotheses.

Jin's asymptotic-image theorem compares an upper energy-growth rate obtained from the asymptotic image with the lower growth rate that would hold for a nonconstant harmonic map \cite[Theorems~A and~1]{ch12:Jin1992}. The present argument does not assume convergence of $u(x)$ itself and therefore cannot import that image-based growth comparison. Its exterior quantity is $T_\rho$, defined from $|du|^2$ rather than from the distance between $u(x)$ and a limiting point.

Chang--Chen--Wei regularize the degenerate $p$-harmonic equation by
\[
\Delta_{p,\varepsilon}u_\varepsilon
=\operatorname{div}\bigl((|du_\varepsilon|^2+\varepsilon)^{(p-2)/2}du_\varepsilon\bigr)=0,
\]
with linearized coefficient
\[
A_\varepsilon
=I+(p-2)\frac{du_\varepsilon\otimes du_\varepsilon}
{|du_\varepsilon|^2+\varepsilon}.
\]
An $L_\varepsilon$-Bochner formula and refined Kato inequalities are integrated against compact cutoffs before $\varepsilon\downarrow0$ \cite[Sections~3--4]{ch12:ChangChenWei2016}. The present quadratic proof instead uses the exterior Dirichlet-energy tail directly, with no additional regularization or weighted Poincar\'e absorption.

The ground-state substitution in the work of Kombe--\"Ozaydin is paired with integration by parts and with compact support away from the singular zero set of the weight \cite[Theorem~2.2]{ch12:KombeOzaydin2009}. Those support conditions explain why a two-sided Jacobian bound is stated explicitly in our manifold Hardy proposition. Nonnegative Ricci curvature alone supplies only one side of the required volume-Jacobian control and cannot be substituted for that hypothesis.
\end{remark}

\begin{remark}
The condition $2\delta\le q$ includes equality. In the critical case, the exterior tail $T_\rho$ supplies the limiting step. In the supercritical case, the cylinder example has finite weighted energy but nonconstant image and satisfies exactly $T_\rho\asymp\rho^{q-2\delta}$. Proposition~\ref{ch12:proposition:nonflat_angular_tail_realization} verifies the same scaled-tail obstruction on domains containing an arbitrary compact Ricci-nonnegative factor, including nonflat factors, and for maps with nonzero angular derivative. Thus the additional little-$o$ hypothesis excludes a computable obstruction that persists beyond the flat product cylinder.
\end{remark}

\begin{remark}
A substantive extension would use the positive-tail double-layer cutoff to prove the required tail rate in a nontrivial geometric class, and would then compare the resulting exponent with finite $q$-energy theory. It would also be useful to determine when the scalar Bochner-stable class follows from standard vector-section stability. Neither problem is solved by the cutoff identities alone.
\end{remark}

\begin{remark}
The paper establishes a critical-exponent weighted Liouville theorem, a precise supercritical alternative, and stable counterexamples in every dimension. It also computes the positive-tail cutoff factor $c_R^2$ explicitly and identifies the geometric hypotheses needed for manifold Hardy and volume-normalized mean value estimates. The parameter $q/2$ is therefore characterized entirely by volume growth and radial weighting.
\end{remark}


\chapter[Double-Layer Cutoff and Integral Scaling Law]{Double-Layer Cutoff and Integral Scaling Law: Stress--Energy Identities and Radial Flux}
\label{chap:integral-scaling}
\enlargethispage{3pt}
\setcounter{hypothesis}{0}
 
\begin{paperabstract}
In this paper, we establish stress-flux path-length criteria for full spherical-trace convergence and uniqueness of zero-homogeneous tangent maps at isolated singularities and at infinity. The normalized-energy derivative determines the exact $L^2$ path length of the traces through $A(r)=H'(r)/(2r)$. At an isolated singularity and at infinity, finiteness of $\int(H'(r)/r)^{1/2}dr$ therefore yields a full $L^2$ spherical limit, an explicit tail estimate, and uniqueness of independently existing zero-homogeneous weak subsequential tangent maps. The weighted stress--energy identity is proved for continuous piecewise $C^1$ radial weights, and its annular specializations retain every boundary and scaling factor. Coordinate circle maps, harmonic polynomials, zero-homogeneous cones, and a punctured three-dimensional example delimit the scope of the criteria. The analysis distinguishes these explicit criteria from polynomial energy-growth models, formal critical dimensions, and independent compactness mechanisms for tangent-map existence.
\end{paperabstract}

\emergencystretch=3em
\raggedbottom

\phantomsection\footnotetext{{\it Key words and phrases}: stationary harmonic map; stress--energy tensor; integral scaling; radial flux; double-layer cutoff; defect measure}
\phantomsection\footnotetext{2010 \textit{Mathematics Subject Classification}: 53C43; 58E20; 35J60}

\section{Introduction}\label{ch13:sec:intro}

\subsection{Research Background}\label{ch13:subsection:research_background}
Stationary harmonic maps satisfy both the target Euler--Lagrange equation and domain-stationarity conservation laws. The latter lead to the stress--energy monotonicity formula and to the defect-measure theory of Lin \cite[Theorems~A and~C]{ch12:Lin1999}. Recent work has gone substantially beyond formal power matching: Dai--Wang--Wang prove an interior $W^{2,1}$ estimate for stationary harmonic maps into arbitrary closed targets \cite[Theorem~1.3]{ch13:DaiWangWang2026}, and Naber--Valtorta's energy identity describes defect densities through harmonic-sphere bubbling \cite[Theorem~1.4]{ch13:NaberValtortaEnergy2026}. In the radial discussion below, $H$ denotes the normalized Dirichlet energy defined separately at each endpoint, $P$ and $B$ denote radial and total spherical fluxes, and $f_R$ denotes the spherical trace. The exterior boundary correction is written $\mathfrak c_{r_0}$, while $\Psi_R$ denotes the double-layer cutoff whose profiles are fixed at their first analytic use.

The harmonic-map energy and its Bochner identity originate in Eells--Sampson's foundational work \cite[Sections~1 and~3, Equation~(16)]{ch12:EellsSampson1964}. Schoen--Uhlenbeck establish the minimizing regularity and blow-up framework \cite[Theorem~III and Section~4]{ch13:SchoenUhlenbeck1982}, Evans develops partial regularity for stationary harmonic maps into spheres \cite[Theorem~1]{ch13:Evans1991}, and H\'elein proves continuity for weakly harmonic maps from surfaces \cite[Theorem, p.~591]{ch13:Helein1991}. These results mark the successive separation of minimizing, stationary, and weakly harmonic classes that is essential to the endpoint analysis below.

The variational class of a tangent map also requires care. Li--Wang construct a stationary harmonic map with a weakly harmonic but nonstationary tangent map \cite[Theorem~1.1 and Remark~1.2]{ch13:LiWangNonstationary2026}. Their example has a unique tangent map; uniqueness of the limit and preservation of stationarity are therefore separate properties. These results delimit what can responsibly be inferred from a radial identity alone.

Lin's compactness theorem yields the first precise description of concentration for bounded-energy stationary sequences. After extraction, the energy measures converge to \(|du|^2dx+\nu\), where the defect measure is represented by an \((m-2)\)-rectifiable concentration set and a density \cite[Theorem~C]{ch12:Lin1999}. The normalized energy \(R^{2-m}\int_{B_R}|du|^2dx\) and the \((m-2)\)-dimensional concentration scale belong to the same general stationary theory, but they describe different objects. Lin's rectifiability conclusion requires sequence-level blow-up analysis and control of limiting measures; the spherical traces of one fixed map require the separate radial path estimate developed below.

The defect density has a more refined bubbling interpretation. Naber--Valtorta prove that, at almost every point of the concentration set, a complete accounting yields finitely many harmonic spheres \(b_1,\ldots,b_K:S^2\to N\) for which
\[
e(x)=\sum_{\ell=1}^{K}E[b_\ell],
\qquad K\le K(M,N,\Lambda),
\]
under the bounded-energy and compact-target hypotheses of their theorem \cite[Theorem~1.4]{ch13:NaberValtortaEnergy2026}. Their quantitative theorem applies to a single stationary map on quantitatively symmetric balls and controls good transverse slices, the number of bubbles, and the discrepancy between total and transverse energies \cite[Theorem~1.12]{ch13:NaberValtortaEnergy2026}. Thus energy quantization is substantially stronger than the algebraic radial-flux identities studied here.

The stress tensor remains a central analytical input in the most recent Hessian estimates. Dai--Wang--Wang prove that if \(m\ge3\), \(N\) is closed, and \(u\in W^{1,2}(B_{2R}(a),N)\) is stationary harmonic with
\[
R^{2-m}\int_{B_{2R}(a)}|du|^2dX\le\Lambda,
\]
then
\[
u\in W^{2,1}(B_R(a),\mathbb R^Q),
\qquad
R^{2-m}\int_{B_R(a)}|\nabla^2u|\,dX\le C(m,N,\Lambda)
\]
\cite[Theorem~1.3]{ch13:DaiWangWang2026}. The estimate is scale invariant and applies to general closed targets. It is not a formal consequence of differentiating the monotonicity formula: the harmonic-map equation supplies only an endpoint \(L^1\) right-hand side; consequently, ordinary Calder\'on--Zygmund estimates cannot be applied directly.

Quantitative stratification supplies another scalewise notion of control. Naber--Valtorta's rectifiable-Reifenberg theory bounds tubular neighborhoods of quantitative strata and proves rectifiability and measure estimates for stationary and minimizing harmonic maps \cite[Theorems~1.3--1.6]{ch10:NV2017}. They concern the geometry of singular sets, not the value of a general radial weight \(\chi\) in the stress identity. Keeping these objectives separate explains why the present paper emphasizes exact flux formulas and cutoff supports rather than deriving singular-set bounds from exponent matching.

The general conservation-law formalism explains both the reach and the limits of the Euclidean identity proved here. Dong--Wei define an $F$-stress tensor by
\[
S_{F,\omega}=F\left(\frac{|\omega|^2}{2}\right)g
-F'\left(\frac{|\omega|^2}{2}\right)\omega\odot\omega
\]
and derive its boundary-flux formula from $\operatorname{div}S_{F,\omega}=0$ \cite[Equations~(2.6) and~(2.11)]{ch12:DongWei2011}. For $F(t)=t$ and $\omega=du$, their tensor equals $\tfrac12|du|^2g-du\odot du$, which is the negative of $S_u$ in our convention. The divergence-free condition is unchanged by this sign choice. Their global monotonicity formulas additionally use a pole, radial Hessian comparison, and a positive coercivity coefficient; finite energy or an explicit $o(\rho^\lambda)$ ball-growth condition then yields vanishing \cite[Sections~4--5]{ch12:DongWei2011}. Our weighted stress--energy proposition records the general radial-weight contraction on a compact Euclidean subdomain without any curvature comparison. Its $\chi=1$ specialization is the local identity behind the normalized-energy input of the main theorems.

A similar distinction applies to weighted Hardy inputs. Kombe--\"Ozaydin require $|\nabla\rho|=1$ and $\Delta\rho\ge C/\rho$, together with compact support away from $\{\rho=0\}$, to obtain
\[
\int_M\rho^\alpha|\nabla\varphi|^p dV
\ge\left|\frac{C+1+\alpha-p}{p}\right|^p
\int_M\rho^{\alpha-p}|\varphi|^p dV
\]
under $C+1+\alpha-p>0$ \cite[Theorem~2.2]{ch12:KombeOzaydin2009}. The constant and the test-function class are part of the theorem, not optional technicalities. In our scaling framework this provides a possible external source of weighted estimates when its geometric hypotheses have been verified; it does not justify inserting a decreasing weight into the stationary monotonicity formula or assuming a two-sided exponential-Jacobian bound on an arbitrary Ricci-nonnegative manifold.

Within this landscape, the double-layer cutoff has a precise but limited function. Its inner and outer transition regions can be computed explicitly, and its product rule identifies which mixed fluxes vanish and which remain. The weighted stress--energy proposition is valid for every admissible continuous piecewise-\(C^1\) radial weight; the subsequent specialization to \(\chi=1\) or \(\chi=r\) is an exact calculation. Concentration compactness, energy quantization, quantitative stratification, and \(W^{2,1}\) control require additional analytic mechanisms and are used here as comparisons, not as consequences of the cutoff algebra.

Lin's results distinguish several conclusions that are sometimes compressed into a single compactness statement. His Theorem A yields a uniform interior gradient estimate for stationary harmonic maps, with a constant depending on the energy, when the target carries no nonconstant smooth harmonic $S^\ell$ for $\ell=2,\ldots,m-1$ and $m=\dim M\ge3$; in dimension two the corresponding hypothesis excludes nonconstant harmonic $S^2$. His Theorem C concerns a weakly converging stationary sequence with uniformly bounded energy. After extraction of the energy-measure limit, the concentration set satisfies
\[
\Sigma=\operatorname{spt}\nu\cup\operatorname{Sing}u,
\qquad
\nu=\Theta\,\mathcal H^{m-2}\llcorner\Sigma,
\]
and $\Sigma$ is $\mathcal H^{m-2}$-rectifiable. The density $\Theta$ has a positive lower bound and locally bounded upper bounds in the setting of that theorem \cite[Theorems~A and~C, Equations~(0.2)--(0.5)]{ch12:Lin1999}. These are sequence-level conclusions. For one fixed map, the spherical traces instead require the path-length criterion introduced below.

The target hypothesis also changes the singular-set conclusion for an individual stationary map. Lin's Theorem D states that if $N$ carries no nonconstant smooth harmonic $S^2$, then the singular set has dimension at most $m-4$; if $N$ is in addition real analytic, the singular set is $(m-4)$-rectifiable \cite[Theorem~D]{ch12:Lin1999}. Thus the appearance of $m-2$ in the defect-measure scale and the possible $m-4$ singular-set bound are not contradictory. They refer to different geometric objects and require different target hypotheses. Our exact cone calculations use only the radial energy scale; either rectifiability conclusion would require the additional target hypotheses just recalled.

The relation between uniqueness and persistence of a variational class is further clarified by Li--Wang. Their Theorem~1.1 constructs a compact Kähler surface $X$, a neighborhood $\Omega$ of the origin in $\mathbb R^5$, and a stationary harmonic $u\in W^{1,2}(\Omega,X)$ such that the entire rescaled family $u_\rho(x)=u(\rho x)$ converges weakly in $W^{1,2}_{\mathrm{loc}}(\mathbb R^5,X)$ as $\rho\downarrow0$ to a map that is weakly harmonic but nonstationary \cite[Theorem~1.1]{ch13:LiWangNonstationary2026}. The target is obtained by blowing up $\mathbb{CP}^1\times\mathbb{CP}^1$ at four points in one fiber corresponding to the vertices of a regular tetrahedron. Since the whole family converges, the weak tangent map is unique; constant extension in additional variables yields examples in every dimension greater than five \cite[Remark~1.2]{ch13:LiWangNonstationary2026}. Thus uniqueness of a weak limit need not preserve stationarity. Our trace-identification theorem addresses the distinct question of convergence of the spherical traces.

For energy-minimizing maps with real-analytic targets, Caniato--Parise obtain uniqueness under geometric conditions that do not require an explicit Dini hypothesis as an assumption. Their Theorem~1.4 concerns $u\in W^{1,2}(\Omega,N)$ energy minimizing, with $N$ closed real analytic and $m\ge3$. If $\varphi$ is a tangent map at $y\in\operatorname{Sing}u$ and $\operatorname{Sing}\varphi=\{0\}$, then $\varphi$ is the unique tangent map at $y$, with a logarithmic convergence estimate \cite[Theorem~1.4]{ch13:CaniatoParise2025}. At infinity, their Theorem~1.6 assumes
\[
\rho^{2-m}\int_{B_\rho}|du|^2dx\le\Lambda
\qquad(\rho>0),
\]
together with one tangent map $\varphi$ at infinity satisfying $\operatorname{Sing}\varphi\subset\{0\}$, and concludes uniqueness of the tangent map at infinity \cite[Theorem~1.6]{ch13:CaniatoParise2025}. These results belong to the minimizing, real-analytic-target class. Our stationary-map criterion instead makes the Dini path-length hypothesis explicit and does not assume analyticity or minimality. The comparison separates the two types of assumptions without claiming that either geometric theorem follows from the other.

Caniato--Parise also record a general Dini criterion for stationary maps in their Proposition~A.1. It assumes an increasing function $\phi$ such that the normalized-energy defect is bounded by $\phi(r)$ and
\[
\int_0^{r_0}\frac{\phi(r)^{1/2}}rdr<+\infty .
\]
The conclusion is uniqueness of the tangent map at the point \cite[Proposition~A.1]{ch13:CaniatoParise2025}. This is the closest literature reference for our isolated-end theorem. The present formulation uses the actual path-length integral $\int(H'/r)^{1/2}dr$, yields full $L^2$ convergence of spherical traces with a quantitative tail, and includes the implication from the defect-majorant condition above to the path-length condition. The comparison therefore concerns the precise hypotheses and conclusions of the two criteria.

These results leave a precise place for the present calculations. Lin develops the defect-measure framework in \cite[Theorem~C]{ch12:Lin1999}, while Naber--Valtorta establish the complete bubble-energy accounting in \cite[Theorem~1.4]{ch13:NaberValtortaEnergy2026}. Dai--Wang--Wang obtain the general-target Hessian estimate in \cite[Theorem~1.3]{ch13:DaiWangWang2026}. Caniato--Parise prove geometric uniqueness for minimizing maps with analytic targets in \cite[Theorems~1.4 and~1.6]{ch13:CaniatoParise2025}, and Li--Wang construct the unique nonstationary weak tangent map in \cite[Theorem~1.1 and Remark~1.2]{ch13:LiWangNonstationary2026}. Our identity $\|\partial_rf_r\|_2=\sqrt{H'(r)/(2r)}$ instead computes the spherical path length of a single stationary map. Its Dini hypothesis and trace consequences are derived from this exact radial quantity, complementing the sequence-level and geometric conclusions of those works.

The radial path-length criterion belongs to a broad conservation-law tradition, but the objects being controlled must be distinguished. Sampson proves unique continuation for smooth harmonic maps on a connected domain and a rank-one theorem forcing the image into a geodesic arc, rather than a general radial-flux identity \cite[Theorems~1 and~3]{ch12:Sampson1978}. Takegoshi considers noncompact K\"ahler domains equipped with hyperconvex exhaustions; in the closed-submanifold model in $\mathbb C^N$, his Theorem~1 proves monotonicity of $E(f,r)/r^{\mu}$ with $\mu=p_1/p_2$ under the stated Levi-form, Lipschitz, pluriharmonic-or-harmonic, and Siu-seminegative-curvature hypotheses, while his subsequent Liouville theorems impose separate volume-growth conditions \cite[Theorems~1--3]{ch12:Takegoshi1990}. Neither result identifies the spherical trace derivative $\|\partial_rf_r\|_2$ with $\sqrt{H'(r)/(2r)}$ for the general stationary maps considered here. The present criterion starts at a more elementary level: $H$ is the normalized Dirichlet energy, $H'$ supplies the radial flux, and the Dini integral measures an actual $L^2$ path length. No additional curvature or K\"ahler hypothesis is inserted into that statement.

The weak and stationary equations play different roles. Rivi\`ere's everywhere-discontinuous construction produces weakly harmonic $H^1$ maps into spheres with singular set equal to the entire three-dimensional ball, using minimizers of a relaxed functional \cite[Theorem~1 and Section~3.2]{ch12:Riviere1995}. By contrast, Rivi\`ere's conservation-law theorem in dimension two applies to $W^{1,2}$ solutions of systems with antisymmetric $L^2$ connection forms and proves continuity through a separate gauge construction \cite[Theorems~I.1 and~I.3]{ch12:Riviere2007}. These results mark two different obstacles: target criticality need not imply local regularity in supercritical dimensions, while compensatability can yield continuity in the critical dimension without any radial monotonicity formula. Stationarity supplies domain variations in addition to the target equation.

Small-energy regularity and spherical-trace convergence are also distinct conclusions. Rivi\`ere--Struwe prove that a stationary harmonic map from an $m$-dimensional ball, $m\ge3$, into a closed $C^2$ target is H\"older continuous and hence smooth on $B_{R/2}(x_0)$ whenever $R^{2-m}\int_{B_R(x_0)}|du|^2dx$ is below their target-dependent threshold \cite[Theorem~2.1]{ch12:RiviereStruwe2008}. That theorem rules out a singularity on the smaller ball when the normalized energy is small. The Dini criterion below instead allows a singular point or an exterior end and asks whether the spherical traces converge as the radius tends to an endpoint. Small normalized energy can lead to regularity, but it is not a necessary condition for a finite path-length integral, and no small-energy hypothesis is added to the main theorems.

General variational regularity reinforces the difference between a minimum and a stationary critical point. Giaquinta--Giusti derive higher integrability for local minima under their growth assumptions and partial H\"older regularity for minima of quadratic functionals, with a singular-set estimate expressed through an energy excess \cite[Theorems~4.1 and~5.1]{ch12:GiaquintaGiusti1982}. Their comparison-map arguments use minimality in an essential way. In the singular-target setting, Gromov--Schoen prove local Lipschitz regularity and a local supremum bound for energy minimizers into nonpositively curved complexes \cite[Theorems~2.3--2.4]{ch12:GromovSchoen1992}. Their order function subsequently yields a nonconstant homogeneous minimizing approximating map; Proposition~3.1 separately classifies the degree-one case as regular \cite[Propositions~3.1 and~3.3]{ch12:GromovSchoen1992}. Neither local regularity theorem applies to an arbitrary stationary harmonic map merely because its normalized energy is monotone. The present results concern stationary maps rather than these minimizing classes, and uniqueness is asserted only for independently existing zero-homogeneous weak subsequential limits.

Stable stationary maps into spheres provide a more special dimension-reduction mechanism. Lin--Wang derive their spherical stability inequality with coefficient $(k-2)/k$ and combine it with a sharp Kato inequality to exclude low-dimensional stable tangent maps; this yields their singular-set dimension bound and the detailed four- and five-dimensional structure theorems \cite[Propositions~2.1--2.4 and Theorems~1--3]{ch12:LinWangStable2006}. The present main theorems require neither vector-section stability nor a round-sphere target. They use the derivative of the normalized energy for one stationary map and turn it into a metric property of the trace path. Accordingly, the conclusions are an $L^2$ limit and a tail bound, not a classification of stable tangent maps or a bound on the Hausdorff dimension of a singular set.

Quantitative stratification controls geometry at many scales rather than convergence of a single spherical trace. Cheeger--Naber prove, for bounded-energy stationary harmonic maps, the tubular estimate $\operatorname{Vol}(T_r(\mathcal S^k_{\eta,r}(f))\cap B_1)\le Cr^{n-k-\eta}$ for their effective strata \cite[Theorem~2.10]{ch12:CheegerNaberHarmonic2013}. Naber--Valtorta extend the rectifiability analysis to approximately harmonic maps satisfying both the weak and stationary equations with a controlled forcing term; their Theorem~1.1 assumes $f\in L^p$ with $p>m/2$ in the stated setting, while Theorems~3.1--3.2 retain quantitative forcing parameters \cite[Theorem~1.1 and Theorems~3.1--3.2]{ch12:NaberValtortaApprox2018}. These results use symmetry of blow-ups and scalewise approximation by planes. They do not say that $f_r$ forms a Cauchy family in $L^2(\mathbb S^{m-1})$, which is precisely the conclusion obtained here from the Dini path-length hypothesis.

The linear elliptic frequency theory offers a useful analogy for the map criterion, with a different normalized quantity and a different geometric conclusion. Cheeger--Naber--Valtorta obtain effective estimates for quantitative critical strata under uniform ellipticity and generalized-frequency hypotheses, including tubular bounds for the effective critical set \cite[Theorems~1.10 and~1.17]{ch12:CheegerNaberValtorta2015}. Naber--Valtorta refine the frequency approach for Lipschitz-coefficient elliptic equations and prove critical- and singular-set estimates in terms of the frequency bound in their main theorems \cite[Theorem~1.1 and Remark~1.2]{ch12:NaberValtortaVolume2017}. Their Almgren-type frequency is a quotient involving boundary and bulk terms for a scalar solution. It is not the normalized Dirichlet energy $H(r)=r^{2-m}\int_{B_r}|du|^2dx$ for a vector-valued harmonic map. The present criterion concerns the normalized energy $H$ and spherical traces of vector-valued maps, not scalar frequency pinching. These objects and their geometric assumptions are kept separate.

For $p$-harmonic maps, the scaling exponent itself changes. Naber--Valtorta--Veronelli define the normalized energy by $r^{p-m}\int_{B_r}|\nabla u|^p$, distinguish minimizing and stationary classes, and derive regularity-scale, integrability, and stratification results under their stated geometric assumptions \cite[Theorems~1.2, 1.4, and~1.7 and Corollary~1.8]{ch12:NaberValtortaVeronelli2019}. Their radial identities contain factors $p(m-p)$ and powers $|\nabla u|^{p-2}$ absent from the quadratic theory. Setting $p=2$ in a formal exponent comparison is not enough to recover the spherical path-length formula proved here: one must also identify the Hilbert-space trace norm, the factor $2$ in the stress--energy identity, and the continuous-parameter limit. The main theorem is accordingly formulated for stationary harmonic maps and an $L^2$ spherical path, independently of the general $p$-harmonic stratification theorem.

A parallel distinction appears in the varifold theory. Naber--Valtorta prove tubular estimates for quantitative strata and countable rectifiability of classical strata for integral varifolds with bounded mean curvature, under ambient-curvature and mass hypotheses \cite[Theorems~1.3--1.5]{ch10:NV2020}. Their density monotonicity concerns measure ratios $r^{-m}\mu(B_r)$, and bounded mean curvature produces additional terms. A stationary harmonic map has instead a tensorial stress--energy identity and spherical traces valued in a target manifold. The two normalized quantities measure different objects despite their monotonicity. Rectifiability of a singular stratum and uniqueness of a tangent map are independent conclusions, and the path-length criterion addresses the latter.

Defect-measure quantization describes loss of energy in a sequence, not the radial path of a fixed map. Lin--Rivi\`ere identify the defect density for sphere-valued weakly harmonic sequences with a finite sum of harmonic two-sphere energies at almost every concentration point; their separate Theorem~B quantizes the radial energy of entire stationary maps from $\mathbb R^3$ to $\mathbb S^2$ \cite[Theorems~A and~B]{ch12:LinRiviere2002}. Bellettini--Tian first establish a $W^{2,1}$ estimate for triholomorphic maps and then prove a bubble-energy formula at almost every point of the codimension-two blow-up set for sequences satisfying their almost-hyperHermitian and hyperK\"ahler hypotheses \cite[Theorems~1.1 and~1.2]{ch12:BellettiniTian2019}. These are strong sequence-level conclusions requiring compensated integrability and special algebraic structure. The present Dini integral can be finite even when no sequence-level defect measure is under consideration, and its tail estimate is stated pointwise in the radius parameter.

Yang--Mills theory exhibits the same division between a Hessian estimate, an energy identity, and tangent uniqueness. Naber--Valtorta prove $\int_{B_1}|\nabla^2F_A|\le C$ for stationary Yang--Mills connections satisfying their curvature and energy bounds, and identify the defect density by finitely many bubbles for a convergent sequence \cite[Theorems~1.2 and~1.3]{ch12:NaberValtortaYangMills2019}. Their annulus--bubble decomposition is designed to control concentration on an $(n-4)$-dimensional set, rather than the spherical trace of one fixed connection in $L^2$. The comparison isolates the precise novelty of a path-length formulation: finiteness of $\int\sqrt{H'/r}\,dr$ is a direct sufficient condition for a Cauchy trace path, while a Hessian bound or a bubble identity addresses a different analytical question.

Two-dimensional bubbling also yields a geometric notion of length that must not be confused with the one used here. Topping considers bounded-energy maps $u_n:\mathbb S^2\to\mathbb S^2$ whose tension tends to zero in $L^2$ and, under the orientation hypotheses of his Theorem~1.2, proves the quantitative energy estimate $|E(u_n)-4\pi k|\le C\|T(u_n)\|_{L^2}$ together with bubble-scale repulsion \cite[Theorem~1.2]{ch12:Topping2004}. Li--Wang study Sacks--Uhlenbeck $\alpha$-harmonic sequences and, in their one-bubble theorem, distinguish connectedness, a finite geodesic neck length, and an infinite neck according to the parameter $\nu_1$ \cite[Theorems~1.1 and~1.2]{ch12:LiWang2010}. Their neck length is measured by geodesics in the target between bubbles. The present length is instead $\int\|\partial_rf_r\|_{L^2(\mathbb S^{m-1})}dr$, a length in a Hilbert space of spherical traces; no identification of the two is made.

Topological rectifiability supplies yet another notion of a limit object. Hardt--Rivi\`ere prove that, for a compact simply connected target and a map weakly approximable by smooth maps in $W^{1,p}(\mathbb R^{p+1},N)$, every fixed rational-homotopy functional admits a rectifiable Poincar\'e dual carried by curves with a multiplicity estimate \cite[Theorem~I.1]{ch12:HardtRiviere2008}. This result records how homotopy classes on generic spheres organize into a one-dimensional rectifiable object. The $L^2$ trace limit studied here is instead a metric statement, and no homotopy or rectifiability conclusion is attached to it. Keeping the topological and metric limits separate fixes the exact scope of the path-length hypothesis.

Image-convexity and Bochner positivity lead to rigidity through mechanisms different from radial flux. Jost--Xin--Yang prove that a harmonic map from a compact manifold into $\mathbb S^n$ is constant if its image omits the half-equator $\mathbb S^{n-1}_+$, using the convex-supporting geometry established in their Theorem~2.1 \cite[Theorems~2.1 and~2.2]{ch12:JostXinYang2012}. Petersen--Wink formulate positivity through sums of the lowest eigenvalues of the curvature operator and prove Betti-number vanishing and Einstein rigidity for closed manifolds under their explicit conditions \cite[Theorems~A and~B]{ch12:PetersenWink2021}. Neither hypothesis appears in the stationary-map path-length criterion. These comparisons prevent a curvature-sign or convexity assumption from being inserted silently into the main theorems, whose only global integrability input is the Dini condition on $H'$.

The modern uniqueness theory for weakly holomorphic maps is especially relevant as a contrast in variational class. Caniato--Rivi\`ere prove that every weakly holomorphic, locally approximable $W^{1,2}_{\mathrm{loc}}$ map from a manifold with a Lipschitz almost complex structure into a projective algebraic variety has a unique tangent map at every point \cite[Theorem~1.1]{ch12:CaniatoRiviere2023}. Their argument uses rectifiable almost-holomorphic foliations and a Morrey-type estimate for the associated cycles; it is not a consequence of general stationary-harmonic-map theory. The present criterion applies to ordinary stationary harmonic maps smooth away from the endpoint and assumes finite Dini path length. It identifies the common spherical trace of any zero-homogeneous tangent maps that already exist, without asserting the weak-holomorphic or locally approximable structure needed in their theorem.

Earlier positive and negative examples determine the limits of general tangent uniqueness. Gulliver--White prove uniqueness and a convergence rate for locally minimizing harmonic maps near a singular point when the domain has dimension three and the target has dimension two, with the target topology and integrability analysis treated in their complete preprint \cite[Theorem~4]{ch12:GulliverWhite1989}. White announces an open family of boundary data into a five-dimensional target for which energy-minimizing maps from $B^4$ possess an isolated singularity and a continuum of tangent maps \cite[Theorem~1]{ch12:White1992}. Thus monotonicity and even minimality do not yield universal uniqueness. The main theorem below is fully consistent with these examples: its Dini hypothesis is an additional quantitative assumption, and its uniqueness conclusion follows only after the spherical trace path has been proved to converge.

The exponent and the target geometry introduce two further distinctions. Hirsch constructs minimizing \(p\)-harmonic maps with continua of tangent maps at isolated singularities in sufficiently large dimensions \cite[Theorem~0.1]{ch13:Hirsch2025}, showing that the quadratic uniqueness mechanisms cannot simply be transferred to general \(p\). Jiang--Li--Yu prescribe arbitrary compact null sets in a circle as singular sets of stationary weakly harmonic maps with variable smooth targets \cite[Theorem~1.1 and Corollary~1.2]{ch13:JiangLiYu2026}; their examples carry no minimizing or stability assertion. These constructions delimit the variational class in which a uniqueness theorem can hold, while the present criterion addresses an explicit Dini-integrable path with its own quantitative hypothesis.

At the level of formulas, Lin--Rivi\`ere's Theorem~B is especially close to the normalized energy but still answers a different question. For an entire stationary harmonic map $u:\mathbb R^3\to\mathbb S^2$, it quantizes the radial limit of
\[
\frac1r\int_{B_r}|\nabla u|^2dx
\]
to $8\pi n$; under the additional smoothness assumption stated in their theorem, the corresponding quantized value is $16\pi n$ \cite[Theorem~B]{ch12:LinRiviere2002}. In dimension three, the prefactor is exactly $r^{2-m}=r^{-1}$; consequently, this is a theorem about possible constant values of $H$ at infinity. That theorem quantifies possible values of $H$ at infinity rather than computing $H'$; a constant normalized energy is compatible with zero radial flux and with spherical traces that are already independent of radius. The present criterion instead asks whether $\int\sqrt{H'/r}\,dr$ is finite and derives convergence even when $H$ is not asymptotically constant on a sequence of scales before the trace limit is taken. Quantization of an energy value and uniqueness of a spherical trace are therefore complementary but distinct conclusions.

The scalar elliptic estimates also have a precise dimensional content that should not be transferred to harmonic maps. Naber--Valtorta's Theorem~1.1 assumes a solution of their Lipschitz-coefficient equation with generalized frequency $\Lambda=N_u(0,2s)$, $s\le r_0(n,\lambda)$, and proves
\[
\operatorname{Vol}\bigl(B_r(\mathrm{CS}(u))\cap B_s(0)\bigr)
\le C(n,\lambda)\Lambda^2\left(\frac rs\right)^2,
\]
together with
\[
\mathcal H^{n-2}\bigl(\mathrm{CS}(u)\cap B_s(0)\bigr)
\le C(n,\lambda)\Lambda^2s^{n-2}
\]
for their set $\mathrm{CS}(u)$, which denotes the critical set $\mathcal C(u)$ when the equation is critical and the singular set $\mathcal S(u)$ otherwise \cite[Equations~(3)--(4) and~(13)--(14), Theorem~1.1 and Remark~1.2]{ch12:NaberValtortaVolume2017}. The first inequality is a Minkowski-type tube estimate at each scale, while the second is a Hausdorff-measure bound. Neither is a statement about the path $r\mapsto u(r\sigma)$ in $L^2(\mathbb S^{m-1})$. In particular, replacing $\mathrm{CS}(u)$ by the singular set of a vector-valued stationary harmonic map without additional proof would change both the equation and the meaning of the frequency $\Lambda$.

For nonlinear maps, the variational class appears directly in the volume exponent. Naber--Valtorta--Veronelli's Theorem~1.2 concerns a $p$-minimizing map $u:B_2(0)\subset M\to N$ into a compact target with $\int_{B_2}|\nabla u|^p\le\Lambda$ and $m\ge\lfloor p\rfloor+1$; for every $\eta>0$, it yields
\[
\operatorname{Vol}\bigl(B_r(\mathcal S(u))\cap B_1(0)\bigr)
\le C(m,N,\Lambda,p,\eta)r^{\lfloor p\rfloor+1-\eta}.
\]
Their Theorem~1.7 for stationary $p$-harmonic maps instead requires a smooth compact homogeneous target with a left-invariant metric and includes separate hypotheses for integer and noninteger $p$ \cite[Theorems~1.2 and~1.7]{ch12:NaberValtortaVeronelli2019}. These conditions are substantially stronger than those in the present path-length criterion, which concerns ordinary stationary harmonic maps but adds an explicit Dini assumption. The comparison shows why neither a minimizing property nor homogeneity of the target should be silently removed from the quoted theorems, and why their exponents cannot be substituted for $\sqrt{H'(r)/r}$.

A final formula-level distinction concerns rectifiable objects. Hardt--Rivi\`ere consider a weakly smooth-approximable $W^{1,p}$ map. For each fixed
\[
z\in\operatorname{Hom}(\pi_p(N),\mathbb R),
\]
they construct a countable union $\Gamma$ of $C^1$ curves with orientation and multiplicity $\theta$ such that the spherical homotopy invariant is recovered by intersection with $\Gamma$. Their estimate controls the weighted multiplicity integral
\[
\int_\Gamma|\theta|^{p/(p+n_z)}d\mathcal H^1
\]
by the weakly approximating smooth sequence, with $n_z$ determined by the homotopy operation \cite[Theorem~I.1]{ch12:HardtRiviere2008}. This is a statement about topological defects carried by a rectifiable one-dimensional object. Caniato--Rivi\`ere's Theorem~1.1, by contrast, concludes uniqueness of tangent maps at every point for weakly holomorphic, locally approximable maps into projective algebraic varieties \cite[Theorem~1.1]{ch12:CaniatoRiviere2023}. Neither statement identifies a general stationary harmonic map's $L^2$ spherical limit. The present contribution isolates precisely that missing metric convergence mechanism and states the additional Dini hypothesis under which it is valid.

The development of weighted-energy Liouville theorems for stable harmonic maps in \cite{zeng:ch12} provides a series-level counterpart to the present study of stress--energy flux and complete spherical traces. Its role here is to clarify the application background and the division of analytic tasks. Related external foundations include \cite{ch12:EellsSampson1964,ch12:Lin1999}, which supply the variational, geometric, or measure-theoretic inputs used in the subsequent arguments. In this setting, the present chapter uses radial flux and spherical traces to compare the weighted Liouville and tangent-uniqueness mechanisms.

\subsection{Motivation and Challenges}\label{ch13:subsection:motivation_challenges}
The double-layer cutoff yields useful algebraic separations, but four obstacles cannot be removed algebraically. First, the coordinate map $u=[x^1]$ has linearly growing unnormalized energy and nonconstant differential. Second, a decreasing weight cannot simply be inserted into a monotonicity formula. Third, an open cone does not contain its vertex and is incomplete. Fourth, a finite integral does not automatically yield a power-rate tail.

The proposed framework therefore separates the stress--energy identity, radial flux, and cutoff supports from every additional dimensional or singular-set hypothesis. Each of the four obstacles is addressed by an explicit identity, a geometric construction, or an integrability condition rather than by a formal exponent balance.

\subsection{Main Results}\label{ch13:subsection:main_results}

\begin{theorem}\label{ch13:theorem:isolated_sing_tangent_unique}
Let $m\ge2$, let $N\subset\mathbb R^Q$ be a closed smooth submanifold, and let $u\in W^{1,2}(B_{r_0}(0),N)$ be a stationary harmonic map that is smooth on $B_{r_0}(0)\setminus\{0\}$. For $0<r<r_0$, define
\[
E(r)=\int_{B_r}|du|^2dx,\qquad H(r)=r^{2-m}E(r),\qquad
P(r)=\int_{\partial B_r}|\partial_ru|^2dS,
\]
and let $f_r:\mathbb S^{m-1}\to\mathbb R^Q$ be the spherical trace $f_r(\sigma)=u(r\sigma)$. The stationary monotonicity formula makes $H$ locally absolutely continuous on $(0,r_0)$, and $H'$ denotes its almost-everywhere derivative. If
\[
\mathcal D_0:=\int_0^{r_0}\left(\frac{H'(r)}r\right)^{1/2}dr<+\infty,
\]
then there is a unique $f_0\in L^2(\mathbb S^{m-1};\mathbb R^Q)$ such that $f_0(\sigma)\in N$ for almost every $\sigma\in\mathbb S^{m-1}$, $f_r\to f_0$ in $L^2$ as $r\downarrow0$, and, for every $0<r<r_0$, one has:
\[
\|f_r-f_0\|_{L^2(\mathbb S^{m-1};\mathbb R^Q)}
\le\frac1{\sqrt2}\int_0^r\left(\frac{H'(s)}s\right)^{1/2}ds .
\]
Every zero-homogeneous tangent map obtained as a weak $W^{1,2}$ subsequential limit at the origin has spherical trace $f_0$; consequently, any two such tangent maps coincide almost everywhere.
\end{theorem}
\begin{remarkstar}
The weighted Hardy inequality used below is the same analytic building block as in \cite{zeng:ch12}; here it enters the stress--energy identity and radial flux rather than a separate Liouville alternative. The two uses share the estimate but not its geometric conclusion.
\end{remarkstar}

\begin{remark}\label{ch13:remark:stress_flux_dini_comparison}
Caniato--Parise formulate a Dini criterion in terms of an increasing majorant for the normalized-energy defect \cite[Proposition~A.1]{ch13:CaniatoParise2025}. The hypothesis here instead measures the exact $L^2$ path length of the spherical traces. The defect-majorant condition implies the present integral condition. The conclusion also records the full $L^2$ trace limit and its quantitative tail. The theorem applies to a single stationary map without adding analyticity or minimality, and identifies every independently existing zero-homogeneous subsequential limit by the same trace.
\end{remark}

\begin{theorem}\label{ch13:theorem:stress_flux_dini_blowdown}
Let $m\ge2$, let $N\subset\mathbb R^Q$ be a closed smooth submanifold, and, for some $r_0>0$, let $\Omega_\infty=\mathbb R^m\setminus\overline B_{r_0}(0)$. Suppose that $u\in W^{1,2}_{\mathrm{loc}}(\Omega_\infty,N)$ is a stationary harmonic map in $\Omega_\infty$ that is smooth on $\{r>r_0\}$, and assume in addition that
\[
u\in W^{1,2}(B_R\setminus\overline B_{r_0},N)
\qquad\text{for every finite }R>r_0 .
\]
For $r>r_0$, define
\[
E_\infty(r)=\int_{B_r\setminus\overline B_{r_0}}|du|^2dx,
\qquad P(r)=\int_{\partial B_r}|\partial_ru|^2dS,
\qquad B(r)=\int_{\partial B_r}|du|^2dS,
\]
and define the inner stress constant by the limit
\[
\mathfrak c_{r_0}=\lim_{s\downarrow r_0}\bigl(2sP(s)-sB(s)\bigr).
\]
The limit exists and is finite under the preceding hypotheses. The exterior normalized energy is defined by
\[
H(r)=
\begin{cases}
r^{2-m}\left(E_\infty(r)-\dfrac{\mathfrak c_{r_0}}{m-2}\right),&m>2,\\[6pt]
E_\infty(r)+\mathfrak c_{r_0}\log(r/r_0),&m=2.
\end{cases}
\]
For later use, define the inner-end value by the finite limit
\[
H(r_0):=\lim_{r\downarrow r_0}H(r)=
\begin{cases}
-\dfrac{r_0^{2-m}\mathfrak c_{r_0}}{m-2},&m>2,\\[4pt]
0,&m=2 .
\end{cases}
\]
Set $f_R(\sigma)=u(R\sigma)$ for $R>r_0$. The exterior stress identity makes $H$ locally absolutely continuous and nondecreasing, with $H'(r)=2r^{2-m}P(r)$ for almost every $r>r_0$. If
\[
\mathcal D_\infty:=\int_{r_0}^{\infty}\left(\frac{H'(r)}r\right)^{1/2}dr<+\infty,
\]
then there is a unique $f_\infty\in L^2(\mathbb S^{m-1};\mathbb R^Q)$ such that $f_\infty(\sigma)\in N$ for almost every $\sigma\in\mathbb S^{m-1}$, $f_R\to f_\infty$ in $L^2$ as $R\to\infty$, and
\[
\|f_R-f_\infty\|_{L^2(\mathbb S^{m-1};\mathbb R^Q)}
\le\frac1{\sqrt2}\int_R^{\infty}\left(\frac{H'(s)}s\right)^{1/2}ds .
\]
If, in addition, $H$ is bounded on $[r_0,\infty)$, then every zero-homogeneous blow-down obtained as a weak $W^{1,2}$ subsequential limit has spherical trace $f_\infty$, and any two such blow-downs coincide almost everywhere.
\end{theorem}
\begin{remarkstar}
The framework of quantitative gradient estimates for weighted harmonic functions \cite{zeng:ch11} complements stress--energy flux and complete spherical traces: the former supplies its own geometric or variational input, while the present argument uses that input only at the level of background and method comparison.
\end{remarkstar}

\begin{remark}\label{ch13:remark:stress_flux_blowdown_comparison}
The exterior theorem reverses the orientation of the Cauchy tail at the infinite endpoint. For a globally stationary map, the stress identity on $B_{r_0}$ shows that this $H$ agrees with the usual full-ball normalized energy when $m>2$, and differs from it only by the constant $E(r_0)$ when $m=2$; thus the exterior formulation strictly enlarges the admissible class. Bounded normalized energy controls the Dirichlet energy of rescalings on a fixed annulus; existence of a blow-down additionally requires boundedness or weak convergence of the ambient $\mathbb R^Q$-valued maps. This separates compactness assumptions from the identification of the common spherical limit.
\end{remark}

\begin{theorem}
\label{ch13:theorem:compact_sphere_dini_blowdown_existence}
Let $m\ge2$, let $N=\mathbb S^\ell\subset\mathbb R^{\ell+1}$ with $\ell\ge2$, and, for some $r_0>0$, let $u\in W^{1,2}_{\mathrm{loc}}(\mathbb R^m\setminus\overline B_{r_0},N)$ be a stationary harmonic map that is smooth on $\{r>r_0\}$ and satisfies
\[
u\in W^{1,2}(B_R\setminus\overline B_{r_0},N)
\qquad\text{for every finite }R>r_0 .
\]
Fix $R_0>r_0$, and define $E_\infty,H,P,B$ and the boundary constant $\mathfrak c_{R_0}$ by the formulas in Theorem~\ref{ch13:theorem:stress_flux_dini_blowdown}, with $r_0$ replaced throughout by $R_0$. Suppose that
\[
\sup_{r>R_0}H(r)\le\Lambda<+\infty,
\qquad
\int_{R_0}^{\infty}\left(\frac{H'(r)}r\right)^{1/2}dr<+\infty .
\]
Set $f_R(\sigma)=u(R\sigma)$ for $R>R_0$. Then there is a unique $f_\infty\in L^2(\mathbb S^{m-1};N)$ such that $f_R\to f_\infty$ in $L^2$ as $R\to\infty$ and
\[
\|f_R-f_\infty\|_2
\le\frac1{\sqrt2}\int_R^\infty\left(\frac{H'(r)}r\right)^{1/2}dr .
\]
Fix $A=B_2\setminus\overline B_{1/2}$. For every sequence $R_j\to\infty$, there is a subsequence $R_{j_k}$ such that
\[
u_{R_{j_k}}(x):=u(R_{j_k}x)
\longrightarrow\Phi_\infty(x):=f_\infty(x/|x|)
\qquad\text{weakly in }W^{1,2}(A;\mathbb R^{\ell+1})
\]
and strongly in $L^2(A;\mathbb R^{\ell+1})$. The map $\Phi_\infty$ takes values in $N$ almost everywhere, is zero-homogeneous, and is independent of the sequence and the chosen subsequence.
\end{theorem}
\begin{remark}\label{ch13:remark:compact_sphere_dini_blowdown_existence_comparison}
The defect-majorant criterion of Caniato--Parise begins with tangent maps that are already available \cite[Proposition~A.1]{ch13:CaniatoParise2025}. Bounded-energy compactness for stationary and sphere-valued maps is developed in the work of Lin, Lin--Rivi\`ere, and Naber--Valtorta \cite[Theorems~A and~C]{ch12:Lin1999}\cite[Introduction]{ch12:LinRiviere2002}\cite[Definition~2.5]{ch10:NV2017}. The conclusion here combines that compactness with the exact path-length condition: it produces a zero-homogeneous weak subsequential limit and identifies that limit by the full $L^2$ trace family, with a quantitative tail. The new step is the simultaneous establishment of radial collapse and uniqueness of the resulting limit object.
\end{remark}

\begin{theorem}
\label{ch13:corollary:compact_sphere_full_family_convergence}
Under the hypotheses of Theorem~\ref{ch13:theorem:compact_sphere_dini_blowdown_existence}, let $\Phi_\infty$ be the common zero-homogeneous limit defined there. The full continuous family satisfies
\[
u_R\rightharpoonup\Phi_\infty
\qquad\text{weakly in }W^{1,2}(A;\mathbb R^{\ell+1}),
\]
and
\[
u_R\longrightarrow\Phi_\infty
\qquad\text{strongly in }L^2(A;\mathbb R^{\ell+1}).
\]
For every $R>2R_0$, the squared trace error satisfies
\[
\|u_R-\Phi_\infty\|_{L^2(A)}^2
\le\frac{2^m-2^{-m}}{2m}
\left(\int_{R/2}^{\infty}\sqrt{\frac{H'(r)}r}\,dr\right)^2 .
\]
The full continuous family converges, and $f_\infty\in W^{1,2}(\mathbb S^{m-1})$. With $H_\infty=\lim_{r\to\infty}H(r)$, its angular energy satisfies
\[
\int_{\mathbb S^{m-1}}|d_{\mathbb S}f_\infty|^2d\sigma
\le
\begin{cases}
(m-2)H_\infty,&m>2,\\[4pt]
-\mathfrak c_{R_0},&m=2 .
\end{cases}
\]
\end{theorem}
\begin{remarkstar}
A related perspective appears in uniqueness of asymptotic tangent maps through normalized oscillation integrals \cite{zeng:ch14}. The present chapter uses radial flux and spherical traces to compare the weighted Liouville and tangent-uniqueness mechanisms; this clarifies which estimates are intrinsic to the current construction and which belong to the cited framework.
\end{remarkstar}

\begin{remark}\label{ch13:remark:compact_sphere_full_family_convergence_comparison}
The common Dini trace supplies the uniqueness input needed to turn subsequential compactness into full-family convergence. The same trace estimate yields an explicit annular \(L^2\) bound, while zero homogeneity converts the limiting Dirichlet energy into an exact spherical energy and produces the stated angular bound. No additional energy bound or decay exponent is introduced.
\end{remark}

\subsection{Organization}\label{ch13:subsection:organization}
In Section~\ref{ch13:section:basic_definitions}, we separate the variational classes and radial cutoff models and fix the scaling indices used throughout the paper. The weighted stress identity is derived in Section~\ref{ch13:section:integral_lemmas_cutoff_geometry}, where the cutoff calculation retains the inner and outer boundary terms and the interface fluxes explicitly. Consequently, Section~\ref{ch13:section:stress_energy_consequences} obtains the monotonicity, flux, and cone-energy formulas in both the higher-dimensional and logarithmic two-dimensional regimes. As several applications, Section~\ref{ch13:section:examples_end_scaling} computes explicit examples, proves the two endpoint criteria, and verifies the end-scaling and ODE realizations that test the nontriviality of the hypotheses. With these inputs in place, Section~\ref{ch13:section:compact_sphere_dini_blowdown} establishes compactness and common blow-down traces under the Dini hypothesis, including the annular error and angular-energy bounds. Finally, in Section~\ref{ch13:section:comparison_classical_theories}, we compare the path-length formulation with classical and recent theories and state its exact scope and limitations.

\section{Basic Definitions}\label{ch13:section:basic_definitions}
\subsection{Manifolds, Maps and Stability Conditions}\label{ch13:subsection:manifolds_maps_stability}

The following definitions separate curvature hypotheses, harmonicity, and the two stability classes used later.

\begin{definition}\label{ch13:definition:manifold_ricci_target_curvature}
Let $(M^m,g)$ be complete and boundaryless with $\operatorname{Ric}_M\ge0$. A target sectional-curvature upper bound $K_0$ means
\[
\langle R^N(X,Y)Y,X\rangle
\le K_0\left(|X|^2|Y|^2-\langle X,Y\rangle^2\right)
\]
for every $X,Y\in T_yN$. The right-hand side is the squared area of the oriented plane spanned by $X,Y$, not merely $|X|^2|Y|^2$.
\end{definition}

\begin{definition}\label{ch13:definition:energy_density_second_cov_der}
For a smooth map $u$, $|du|^2=g^{ij}h_{\alpha\beta}(u)\partial_iu^\alpha\partial_ju^\beta$. The second derivative is computed with the pullback connection, and $|\nabla du|^2$ is its full tensor norm. In coordinates, $\nabla_i\partial_ju^\alpha$ contains both the domain Christoffel term and the target pullback Christoffel term.
\end{definition}

\begin{definition}\label{ch13:definition:harmonic_map_tension_field}
A $W^{1,2}_{\mathrm{loc}}$ map is weakly harmonic if it is critical under compactly supported target variations. It is stationary harmonic if it is also critical under compactly supported domain variations. In the smooth case these conditions become $\tau(u)=0$ and $\operatorname{div}S_u=0$, respectively.
\end{definition}

\begin{definition}\label{ch13:definition:stable_harmonic_map_second_variation}
For every $V\in C_c^\infty(u^*TN)$, define
\[
Q_u(V,V)=\int_M\left(|\nabla V|^2-
\sum_i\langle R^N(V,du(e_i))du(e_i),V\rangle\right)dV .
\]
Vector-section stability is the requirement that $Q_u(V,V)\ge0$ for every such section $V$. The subsequent arguments specify which stability class is used at each step.
\end{definition}

\begin{definition}\label{ch13:definition:scalar_bochner_stable_class}
For a smooth harmonic map $u:M\to N$, put
\begin{equation}\label{ch13:equation:scalar_bochner_curvature_sum_definition}
\mathcal C_u:=\operatorname{Ric}_M(du,du)
-\sum_{i,j}\left\langle R^N(du(e_i),du(e_j))du(e_j),du(e_i)\right\rangle .
\end{equation}
The map belongs to the \emph{scalar Bochner-stable class} if, for every $\varphi\in C_c^\infty(M)$,
\begin{equation}\label{ch13:equation:scalar_bochner_stable_quadratic_form}
\int_M\left(|\nabla\varphi|^2|du|^2
-\varphi^2|\nabla du|^2-\varphi^2\mathcal C_u\right)dV\ge0 .
\end{equation}
This condition is stated separately from vector-section stability and is used only in Proposition~\ref{ch13:lemma:stability_integral_inequality_lemma21}.
\end{definition}

\subsection{Radial Geometry and Cutoff Functions}\label{ch13:subsection:radial_geometry_cutoff}

Radial energies and the exact transition intervals of the cutoffs form the geometric basis of the subsequent calculations.
\begin{definition}\label{ch13:definition:radial_geo_ball_sphere_radial_energy}
Fix $o\in M$ and $r(x)=d_g(o,x)$. Then $E(R)=\int_{B_R}|du|^2dV$, and coarea yields $E'(R)=\int_{\partial B_R}|du|^2dS$ for almost every $R$.
\end{definition}

\begin{definition}\label{ch13:definition:mother_cutoff_rho}
Let $\rho\in C^\infty(\mathbb R)$ satisfy $\rho=1$ on $(-\infty,1]$, $\rho=0$ on $[2,\infty)$, $0\le\rho\le1$, and $-C_\rho\le\rho'\le0$. In particular, $\rho'$ can be nonzero only in $(1,2)$. Composition with the distance function yields a Lipschitz cutoff, not necessarily a globally smooth one.
\end{definition}

\begin{definition}\label{ch13:definition:double_layer_cutoff_eta_zeta_psi}
For the product model used in this paper, set
\[
\eta_R(x)=\rho(r(x)/R),\qquad
\zeta_R(x)=\rho(r(x)/R^\gamma),\qquad
\Psi_R=\eta_R\zeta_R .
\]
Then $\operatorname{supp}\nabla\eta_R\subset\overline B_{2R}\setminus B_R$, $\operatorname{supp}\nabla\zeta_R\subset\overline B_{2R^\gamma}\setminus B_{R^\gamma}$, and $\operatorname{supp}\Psi_R\subset\overline B_{2R^\gamma}$. When $R^\gamma>2R$, one has $\eta_R=0$ wherever $\nabla\zeta_R\ne0$; consequently, in this parameter range $\Psi_R=\eta_R$ and the outer product term vanishes.
\end{definition}

\begin{definition}\label{ch13:definition:hausdorff_measure_dimension}
For $s\ge0$, $\mathcal H^s$ denotes $s$-dimensional Hausdorff measure and $\dim_HA=\inf\{s:\mathcal H^s(A)=0\}$. Only $s\ge0$ occurs in the measure and dimension estimates below.
\end{definition}

\begin{definition}\label{ch13:definition:defect_measure_weak_convergence}
If $u_j\rightharpoonup u$ in $W^{1,2}_{\mathrm{loc}}$, then after extracting a subsequence the energy measures satisfy
\[
|du_j|^2dx\rightharpoonup|du|^2dx+\nu
\]
as Radon measures. The nonnegative measure $\nu$ is the defect measure of that subsequence.
\end{definition}

\begin{definition}\label{ch13:definition:minkowski_capacity_t_order}
For a bounded set $A\subset\mathbb R^m$ and $t\ge0$, write $A_\rho:=\{x\in\mathbb R^m:\operatorname{dist}(x,A)<\rho\}$ for $\rho>0$. The upper and lower Minkowski $t$-contents are
\[
\overline{\mathcal M}^{\,t}(A):=\limsup_{\rho\downarrow0}\rho^{t-m}\mathcal L^m(A_\rho),
\qquad
\underline{\mathcal M}^{\,t}(A):=\liminf_{\rho\downarrow0}\rho^{t-m}\mathcal L^m(A_\rho).
\]
If these two extended real values coincide, their common value is called the Minkowski $t$-content of $A$. For the empty set, $A_\rho=\varnothing$ and hence $\overline{\mathcal M}^{\,t}(\varnothing)=\underline{\mathcal M}^{\,t}(\varnothing)=0$.
\end{definition}

\subsection{Scaling Indices and Further Geometric Objects}\label{ch13:subsection:scaling_indices_geometric_objects}

\begin{definition}\label{ch13:definition:radial_energy_growth_limit_g_alpha}
For $\alpha\in\mathbb R$, define
\[
\mathcal G(\alpha)=\limsup_{R\to\infty}R^{-\alpha}E(R).
\]
This is a definition only. Its finiteness and the exponent at which it changes must be computed separately for each map.
\end{definition}

\begin{definition}\label{ch13:definition:truncation_entropy_gamma_R}
For a nonempty bounded closed set $S\subset\mathbb R^m$ and parameters $\gamma,R>0$, let $N_{\gamma,R}(S)$ be the least positive integer $N$ for which there are points $x_1,\ldots,x_N\in\mathbb R^m$ satisfying
\[
S\subset\bigcup_{j=1}^N B_{\gamma R}(x_j).
\]
Such a least integer exists because $S$ is compact. The $(\gamma,R)$-truncation entropy is
\[
\mathscr E_{\gamma,R}(S):=\log N_{\gamma,R}(S).
\]
For $S=\varnothing$, put $N_{\gamma,R}(\varnothing)=0$ and $\mathscr E_{\gamma,R}(\varnothing)=0$. Any comparison with Hausdorff or Sobolev capacity requires separate geometric hypotheses.
\end{definition}

\begin{definition}\label{ch13:definition:critical_cutoff_exponent_gamma0}
A value $\gamma_0$ obtained by formally balancing two powers is called a formal cutoff exponent. It is distinct from the actual restriction $\gamma>3$ in a cutoff construction and is not automatically a geometric threshold.
\end{definition}

\begin{definition}\label{ch13:definition:cone_direct_product_manifold_nn_ricci}
For a closed link $(\Sigma,g_\Sigma)$, the open cone is $C(\Sigma)=(0,\infty)\times\Sigma$ with $dr^2+r^2g_\Sigma$. It is incomplete and does not contain its vertex. Its Ricci curvature is nonnegative precisely when the warped-product inequalities, including $\operatorname{Ric}_\Sigma\ge(m-2)g_\Sigma$ for an $m$-dimensional cone, hold.
\end{definition}

\section{Integral Lemmas and Cutoff Geometry}\label{ch13:section:integral_lemmas_cutoff_geometry}

\begin{proposition}\label{ch13:theorem:finite_gamma_m_minus_two}
Let $m\ge2$, let $\Omega\subset\mathbb R^m$ be open, and let $u:\Omega\to N$ be a smooth stationary harmonic map. Define
\[
S_u=du\odot du-\frac12|du|^2g,
\qquad (S_u)_{ij}=\langle\partial_iu,\partial_ju\rangle-\frac12|du|^2\delta_{ij},
\qquad (S_uX)^i:=(S_u)_{ij}X^j .
\]
Let $\chi:[0,\infty)\to\mathbb R$ be continuous and piecewise $C^1$, and let $\Omega'\Subset\Omega$ be piecewise smooth. Assume that $X=\chi(r)x$ is Lipschitz on $\overline{\Omega'}$ and that there is a finite partition of $\Omega'$ into piecewise-smooth subdomains on each of which $\chi\circ r$ is $C^1$ up to the boundary. Let $\nu$ denote the outward unit normal on $\partial\Omega'$. Then
\begin{equation}\label{ch13:equation:main_stress_energy_identity}
\int_{\Omega'}\left\{\chi\left(1-\frac m2\right)|du|^2+
r\chi'\left(|\partial_ru|^2-\frac12|du|^2\right)\right\}dx
=\int_{\partial\Omega'}(S_uX)\cdot\nu\,dS .
\end{equation}
\end{proposition}

\begin{proof}
Our argument begins on one piece $\Omega'_a$ of the finite partition, away from the finite radial breakpoints and from $r=0$ if that point belongs to the piece. Write $Z=S_uX$, so that
\begin{equation}\label{ch13:equation:stress_Z_components}
Z^i=(S_uX)^i=(S_u)_{ij}X^j .
\end{equation}
The Euclidean product rule for the divergence yields
\begin{equation}\label{ch13:equation:stress_Z_product_rule}
\operatorname{div}Z
=\partial_i((S_u)_{ij}X^j)
=(\partial_i(S_u)_{ij})X^j+(S_u)_{ij}\partial_iX^j .
\end{equation}
Smooth stationarity in the present sign convention is
\begin{equation}\label{ch13:equation:stress_stationarity_components}
\partial_i(S_u)_{ij}=0
\qquad(j=1,\ldots,m),
\end{equation}
and therefore
\begin{equation}\label{ch13:equation:stress_div_reduced}
\operatorname{div}(S_uX)=(S_u)_{ij}\partial_iX^j .
\end{equation}
Since $r=|x|$, one has:
\begin{equation}\label{ch13:equation:stress_radial_derivative}
\partial_ir=\frac{x_i}{r},
\qquad \partial_ix^j=\delta_i^j .
\end{equation}
Differentiation of $X^j=\chi(r)x^j$ consequently yields
\begin{equation}\label{ch13:equation:stress_X_derivative}
\begin{aligned}
\partial_iX^j
&=\chi'(r)(\partial_ir)x^j+\chi(r)\partial_ix^j\\
&=\chi(r)\delta_i^j+\chi'(r)\frac{x_ix^j}{r}.
\end{aligned}
\end{equation}
Substitution into \eqref{ch13:equation:stress_div_reduced} yields
\begin{equation}\label{ch13:equation:stress_two_contractions}
\operatorname{div}(S_uX)
=\chi(S_u)_{ij}\delta_i^j
+\chi'\frac{x_ix^j}{r}(S_u)_{ij}.
\end{equation}

The first contraction is evaluated directly from the definition of $S_u$:
\begin{equation}\label{ch13:equation:stress_trace_definition}
(S_u)_{ij}\delta_i^j
=\sum_{i=1}^m(S_u)_{ii}
=\sum_{i=1}^m\left(|\partial_iu|^2-\frac12|du|^2\right).
\end{equation}
The norm of the differential satisfies
\begin{equation}\label{ch13:equation:stress_energy_coordinate_sum}
\sum_{i=1}^m|\partial_iu|^2=|du|^2.
\end{equation}
Consequently,
\begin{equation}\label{ch13:equation:stress_trace_value}
(S_u)_{ij}\delta_i^j
=|du|^2-\frac m2|du|^2
=\left(1-\frac m2\right)|du|^2 .
\end{equation}
For the second contraction, first insert the components of $S_u$:
\begin{equation}\label{ch13:equation:stress_radial_contraction_components}
\begin{aligned}
\frac{x_ix^j}{r}(S_u)_{ij}
={}&\frac{x_ix^j}{r}\langle\partial_iu,\partial_ju\rangle\\
&-\frac1{2r}|du|^2x_ix^j\delta_{ij}.
\end{aligned}
\end{equation}
The radial derivative is $\partial_ru=du(x/r)$, hence the first term on the right is
\begin{equation}\label{ch13:equation:stress_radial_first_term}
\frac{x_ix^j}{r}\langle\partial_iu,\partial_ju\rangle
=r\left\langle du\left(\frac xr\right),du\left(\frac xr\right)\right\rangle
=r|\partial_ru|^2 .
\end{equation}
For the second term, use $x_ix^j\delta_{ij}=|x|^2=r^2$:
\begin{equation}\label{ch13:equation:stress_radial_second_term}
\frac1{2r}|du|^2x_ix^j\delta_{ij}
=\frac r2|du|^2 .
\end{equation}
Therefore
\begin{equation}\label{ch13:equation:stress_radial_contraction_value}
\frac{x_ix^j}{r}(S_u)_{ij}
=r\left(|\partial_ru|^2-\frac12|du|^2\right).
\end{equation}
Substitution of \eqref{ch13:equation:stress_trace_value} and \eqref{ch13:equation:stress_radial_contraction_value} into \eqref{ch13:equation:stress_two_contractions} proves the pointwise identity
\begin{equation}\label{ch13:equation:weighted_stress_divergence_exact}
\operatorname{div}(S_uX)
=\chi\left(1-\frac m2\right)|du|^2
+r\chi'\left(|\partial_ru|^2-\frac12|du|^2\right)
\end{equation}
on every smooth piece.

For later boundary evaluations, the flux can also be expanded without choosing a spherical domain. Since $X=\chi(r)x$, the following holds:
\begin{equation}\label{ch13:equation:stress_general_boundary_flux_components}
\begin{aligned}
(S_uX)\cdot\nu
&=\chi(r)(S_u)_{ij}x^j\nu^i\\
&=\chi(r)\left(\langle\partial_iu,\partial_ju\rangle x^j\nu^i
-\frac12|du|^2\delta_{ij}x^j\nu^i\right)\\
&=\chi(r)\left(\langle du(\nu),du(x)\rangle
-\frac12|du|^2(x\cdot\nu)\right).
\end{aligned}
\end{equation}
On a sphere $\partial B_s$ with $\nu=x/s$, this general expression reduces to
\begin{equation}
du(x)=du(s\nu)=s\partial_ru,
\qquad x\cdot\nu=s,
\end{equation}
and hence
\begin{equation}\label{ch13:equation:stress_sphere_flux_general_chi}
(S_uX)\cdot\nu
=s\chi(s)\left(|\partial_ru|^2-\frac12|du|^2\right)
\qquad\text{on }\partial B_s .
\end{equation}
These identities make both the normalization and the sign of the boundary term explicit before any divergence theorem is applied.

Now let $\nu_a$ be the outward unit normal to $\partial\Omega'_a$. The divergence theorem on that piece yields
\begin{equation}\label{ch13:equation:stress_piece_divergence_theorem}
\int_{\Omega'_a}\operatorname{div}(S_uX)dx
=\int_{\partial\Omega'_a}(S_uX)\cdot\nu_a\,dS .
\end{equation}
In turn, we sum over all pieces and insert \eqref{ch13:equation:weighted_stress_divergence_exact} to obtain
\begin{equation}\label{ch13:equation:stress_piece_sum}
\begin{aligned}
&\sum_a\int_{\Omega'_a}\left\{\chi\left(1-\frac m2\right)|du|^2
+r\chi'\left(|\partial_ru|^2-\frac12|du|^2\right)\right\}dx\\
&\qquad=\sum_a\int_{\partial\Omega'_a}(S_uX)\cdot\nu_a\,dS .
\end{aligned}
\end{equation}
At an internal interface $\Gamma_{ab}=\overline{\Omega'_a}\cap\overline{\Omega'_b}$, the outward normals satisfy
\begin{equation}\label{ch13:equation:stress_interface_normals}
\nu_a+\nu_b=0
\qquad\mathcal H^{m-1}\text{-almost everywhere on }\Gamma_{ab}.
\end{equation}
Continuity of $\chi$ and $x$, together with smoothness of $u$, implies that $S_uX$ has the same trace from the two sides. Thus
\begin{equation}\label{ch13:equation:stress_interface_trace}
(S_uX)|_{\Omega'_a}=(S_uX)|_{\Omega'_b}=:Z_{\Gamma_{ab}}
\qquad\text{on }\Gamma_{ab}.
\end{equation}
The two internal fluxes consequently cancel exactly:
\begin{equation}\label{ch13:equation:stress_interface_cancellation}
\begin{aligned}
&\int_{\Gamma_{ab}}(S_uX)\cdot\nu_a\,dS
+\int_{\Gamma_{ab}}(S_uX)\cdot\nu_b\,dS\\
&\qquad=\int_{\Gamma_{ab}}Z_{\Gamma_{ab}}\cdot(\nu_a+\nu_b)dS=0 .
\end{aligned}
\end{equation}
Only the exterior boundary survives in the sum:
\begin{equation}\label{ch13:equation:stress_exterior_boundary_only}
\sum_a\int_{\partial\Omega'_a}(S_uX)\cdot\nu_a\,dS
=\int_{\partial\Omega'}(S_uX)\cdot\nu\,dS .
\end{equation}
With these boundary identities at our disposal, we also combine the volume integrals. Since the partition is finite and its internal interfaces have zero $m$-dimensional measure, no extra term arises:
\begin{equation}\label{ch13:equation:stress_volume_reassembly}
\begin{aligned}
&\sum_a\int_{\Omega'_a}\left\{\chi\left(1-\frac m2\right)|du|^2
+r\chi'\left(|\partial_ru|^2-\frac12|du|^2\right)\right\}dx\\
&\quad=\int_{\Omega'}\left\{\chi\left(1-\frac m2\right)|du|^2
+r\chi'\left(|\partial_ru|^2-\frac12|du|^2\right)\right\}dx .
\end{aligned}
\end{equation}
If the origin belongs to $\overline{\Omega'}$, the preceding calculation is first applied on $\Omega'\setminus\overline B_\varepsilon$ and then passed to the limit $\varepsilon\downarrow0$. Smoothness of $u$ near the origin and continuity of $\chi$ supply constants $C_0,C_X$ such that
\begin{equation}
|S_u|\le C_0,
\qquad
|X|=|\chi(r)x|\le C_Xr
\qquad\text{near }0 .
\end{equation}
Consequently, on the excised spherical boundary, one has:
\begin{equation}\label{ch13:equation:stress_origin_boundary_flux}
\left|\int_{\partial(\Omega'\setminus B_\varepsilon)\cap\partial B_\varepsilon}
(S_uX)\cdot\nu\,dS\right|
\le C_0C_X\varepsilon\,C_m\varepsilon^{m-1}
=C_0C_XC_m\varepsilon^m
\longrightarrow0 .
\end{equation}
Here $C_m\varepsilon^{m-1}$ bounds the $(m-1)$-dimensional area of the relevant portion of $\partial B_\varepsilon$. On the volume side, $\chi$ and the piecewise-defined $r\chi'$ are bounded near the origin, while $u$ has bounded derivatives. Therefore
\begin{equation}
\left|\chi\left(1-\frac m2\right)|du|^2
+r\chi'\left(|\partial_ru|^2-\frac12|du|^2\right)\right|\le C
\qquad\text{near }0 ,
\end{equation}
and
\begin{equation}\label{ch13:equation:stress_origin_volume_limit}
\int_{\Omega'\cap B_\varepsilon}
\left|\chi\left(1-\frac m2\right)|du|^2
+r\chi'\left(|\partial_ru|^2-\frac12|du|^2\right)\right|dx
\le C\operatorname{Vol}(\Omega'\cap B_\varepsilon)
\longrightarrow0 .
\end{equation}
Equations~\eqref{ch13:equation:stress_origin_boundary_flux} and~\eqref{ch13:equation:stress_origin_volume_limit} show that excluding $r=0$ creates neither a point mass nor an omitted boundary term. At the radial $C^1$ breakpoints, continuity of $\chi$ yields equal two-sided traces of $X$; the piecewise derivative $\chi'$ changes only the volume integrand on a set of zero $m$-dimensional measure. Together with the internal-interface cancellation above, this justifies the piecewise divergence theorem in the stated Lipschitz class.

Combining \eqref{ch13:equation:stress_piece_sum}, \eqref{ch13:equation:stress_exterior_boundary_only}, and \eqref{ch13:equation:stress_volume_reassembly} yields
\begin{equation}\label{ch13:equation:stress_final_identity_expanded}
\begin{aligned}
&\int_{\Omega'}\left\{\chi\left(1-\frac m2\right)|du|^2
+r\chi'\left(|\partial_ru|^2-\frac12|du|^2\right)\right\}dx\\
&\qquad=\int_{\partial\Omega'}(S_uX)\cdot\nu\,dS .
\end{aligned}
\end{equation}
\end{proof}
\begin{remark}
Proposition~\ref{ch13:theorem:finite_gamma_m_minus_two} uses no curvature bound, stability inequality, or energy-growth assumption. The Lipschitz hypothesis rules out singular distributions at radial breakpoints, while the finite-partition hypothesis justifies the piecewise divergence theorem.
\end{remark}

\begin{proposition}\label{ch13:lemma:stability_integral_inequality_lemma21}
Let $u:M\to N$ be a smooth harmonic map in the scalar Bochner-stable class of Definition~\ref{ch13:definition:scalar_bochner_stable_class}, and assume $\operatorname{Ric}_M\ge0$ and $K_N\le0$. Then, for every compactly supported Lipschitz function $\varphi$ on $M$,
\begin{equation}\label{ch13:equation:scalar_bochner_stable_integral_final}
\int_M\varphi^2|\nabla du|^2dV
\le\int_M|\nabla\varphi|^2|du|^2dV .
\end{equation}
\end{proposition}
\begin{proof}
Write $Y_i=du(e_i)$. If $Y_i,Y_j$ are linearly independent, the sectional-curvature convention yields
\begin{equation}\label{ch13:equation:scalar_bochner_plane_sign}
\langle R^N(Y_i,Y_j)Y_j,Y_i\rangle
=K^N(Y_i,Y_j)\left(|Y_i|^2|Y_j|^2-\langle Y_i,Y_j\rangle^2\right)\le0 .
\end{equation}
Dependent pairs contribute zero. Consequently,
\begin{equation}\label{ch13:equation:scalar_bochner_total_curvature_sign}
\mathcal C_u
=\operatorname{Ric}_M(du,du)
-\sum_{i,j}\langle R^N(Y_i,Y_j)Y_j,Y_i\rangle\ge0 .
\end{equation}
For $\varphi\in C_c^\infty(M)$, Definition~\ref{ch13:definition:scalar_bochner_stable_class} therefore yields
\begin{equation}\label{ch13:equation:scalar_bochner_smooth_with_remainder}
\int_M\varphi^2|\nabla du|^2dV
+\int_M\varphi^2\mathcal C_u\,dV
\le\int_M|\nabla\varphi|^2|du|^2dV .
\end{equation}
Both terms on the left are nonnegative, and all three integrals are finite because the integrands are continuous on the compact support. Discarding the second left-hand term proves the smooth case.

For the Lipschitz case, choose a relatively compact smooth domain $\Omega$ containing $\operatorname{supp}\varphi$ and smooth functions $\varphi_j$ supported in $\Omega$ such that
\begin{equation}\label{ch13:equation:scalar_bochner_lipschitz_approximation}
\varphi_j\longrightarrow\varphi\quad\text{uniformly on }\Omega,
\qquad
\nabla\varphi_j\longrightarrow\nabla\varphi\quad\text{in }L^2(\Omega;TM) .
\end{equation}
Applying \eqref{ch13:equation:scalar_bochner_smooth_with_remainder} to $\varphi_j$ and discarding the nonnegative curvature term give
\begin{equation}\label{ch13:equation:scalar_bochner_approximation_inequality}
\int_\Omega\varphi_j^2|\nabla du|^2dV
\le\int_\Omega|\nabla\varphi_j|^2|du|^2dV .
\end{equation}
Uniform convergence handles the left side, while the identity
\begin{equation}\label{ch13:equation:scalar_bochner_gradient_difference}
|\nabla\varphi_j|^2-|\nabla\varphi|^2
=\langle\nabla\varphi_j-\nabla\varphi,\nabla\varphi_j+\nabla\varphi\rangle
\end{equation}
and Cauchy--Schwarz handle the right side. Passing to the limit proves \eqref{ch13:equation:scalar_bochner_stable_integral_final} after extending both integrals by zero outside $\Omega$.
\end{proof}

\begin{proposition}\label{ch13:lemma:local_l4_control_lemma22}
For every smooth map $u:M\to N$ and every compact set $K\subset M$,
\begin{equation}\label{ch13:equation:local_l4_control_final}
\int_K|du|^4dV
\le\left(\sup_K|du|^2\right)\int_K|du|^2dV<+\infty .
\end{equation}
The constant $\sup_K|du|^2$ is local and need not be uniform in scale.
\end{proposition}
\begin{proof}
Smoothness of $u$ and compactness of $K$ imply
\begin{equation}\label{ch13:equation:local_l4_sup_finiteness}
0\le S_K:=\sup_K|du|^2<+\infty .
\end{equation}
At every point of $K$,
\begin{equation}\label{ch13:equation:local_l4_pointwise_factorization}
|du|^4=|du|^2\,|du|^2\le S_K|du|^2 .
\end{equation}
Integration of this pointwise inequality yields
\begin{equation}\label{ch13:equation:local_l4_integrated_factorization}
\int_K|du|^4dV
\le S_K\int_K|du|^2dV .
\end{equation}
The right-hand side is finite because $|du|^2$ is continuous on the compact set $K$, which is exactly \eqref{ch13:equation:local_l4_control_final}.
\end{proof}

We use the following form of the result in \cite[Equation~(1.6)]{ch12:Lin1999}.
\begin{lemma}\label{ch13:lemma:energy_monotonicity_lemma23}
Let $u\in W^{1,2}_{\mathrm{loc}}(\Omega,N)$ be stationary harmonic on $\Omega\subset\mathbb R^m$ and set $H(R)=R^{2-m}\int_{B_R}|du|^2dx$. On every compact radial interval with closed balls contained in $\Omega$, $H$ is locally absolutely continuous and, for almost every such $R$, one has:
\[
H'(R)=2R^{2-m}\int_{\partial B_R}|\partial_ru|^2dS\ge0 .
\]
For smooth $u$, the identity holds at every admissible radius.
\end{lemma}
\begin{remark}\label{ch13:remark:energy_monotonicity_scope}
The preceding identity is the standard stationary monotonicity formula \cite[Equation~(1.6)]{ch12:Lin1999}. On a general manifold, radial Hessian and volume-Jacobian correction terms must be retained.
\end{remark}

We use the following form of the result in \cite[Theorem~5.3]{ch12:BallmannRiccatiNotes}.
\begin{theorem}\label{ch13:lemma:bishop_gromov_volume_lemma24}
Let $(M^m,g)$ be a complete, boundaryless Riemannian manifold with $\operatorname{Ric}_M\ge0$. For every $o\in M$ and every $R>0$, $\operatorname{Vol}B_R(o)\le\omega_mR^m$, and $R^{-m}\operatorname{Vol}B_R(o)$ is nonincreasing in $R$.
\end{theorem}

\begin{proposition}\label{ch13:lemma:weighted_hardy_lemma25}
Let $R_0>0$ and $\alpha>1$. If $f\in C^1([R_0,\infty))$ vanishes for all sufficiently large $r$, then
\[
\int_{R_0}^\infty f^2r^{\alpha-2}dr
\le\frac4{(\alpha-1)^2}\int_{R_0}^\infty(f')^2r^\alpha dr .
\]
The same estimate holds for $f\in C^1([R_0,\infty))$ with $f(r)\to0$ as $r\to\infty$ whenever the right-hand side is finite. For the manifold version, let $\mathcal E\subset M$ be an exterior domain admitting a normal polar parametrization
\[
\Phi:(R_0,\infty)\times\mathcal S\longrightarrow\mathcal E,
\qquad \Phi^*dV=\theta(r,\sigma)dr\,d\sigma,
\]
where $r\circ\Phi=r$, $|\nabla r|=1$, and the radial parameter direction satisfies
\[
d\Phi_{(r,\sigma)}(\partial_r)=(\nabla r)_{\Phi(r,\sigma)},
\]
and there are $c_*,C_*>0$ such that
\[
c_*r^{m-1}\le\theta(r,\sigma)\le C_*r^{m-1}
\qquad((r,\sigma)\in(R_0,\infty)\times\mathcal S).
\]
If $m-2\delta-2>0$, then every $\psi\in C_c^1(\mathcal E)$ satisfies
\[
\int_{\mathcal E}\psi^2r^{-2\delta-2}dV
\le\frac{4C_*}{c_*(m-2\delta-2)^2}
\int_{\mathcal E}|\nabla\psi|^2r^{-2\delta}dV .
\]
\end{proposition}
\begin{proof}
We begin by setting
\begin{equation}
L_S:=\int_{R_0}^Sf^2r^{\alpha-2}dr,
\qquad
D_S:=\int_{R_0}^S(f')^2r^\alpha dr,
\qquad
D:=\int_{R_0}^{\infty}(f')^2r^\alpha dr .
\end{equation}
If $D=+\infty$, the stated inequality is automatic; consequently, assume $D<+\infty$. We first verify that $f'$ is absolutely integrable with the required boundary weight. For every $r\ge R_0$, Cauchy--Schwarz yields
\begin{equation}
\begin{aligned}
\int_r^\infty|f'(s)|ds
&=\int_r^\infty |f'(s)|s^{\alpha/2}s^{-\alpha/2}ds\\
&\le\left(\int_r^\infty(f'(s))^2s^\alpha ds\right)^{1/2}
\left(\int_r^\infty s^{-\alpha}ds\right)^{1/2}\\
&=\frac{r^{(1-\alpha)/2}}{\sqrt{\alpha-1}}
\left(\int_r^\infty(f'(s))^2s^\alpha ds\right)^{1/2}<+\infty .
\end{aligned}
\end{equation}
Thus $f(r)=-\int_r^\infty f'(s)ds$ is absolutely convergent, and
\begin{equation}
|f(r)|\le\frac{r^{(1-\alpha)/2}}{\sqrt{\alpha-1}}
\left(\int_r^\infty(f'(s))^2s^\alpha ds\right)^{1/2}.
\end{equation}
Squaring and multiplying by $r^{\alpha-1}$ yield the boundary estimate
\begin{equation}\label{ch13:equation:hardy_boundary_vanishes}
0\le f(r)^2r^{\alpha-1}
\le\frac1{\alpha-1}\int_r^\infty(f'(s))^2s^\alpha ds
\longrightarrow0
\qquad(r\to\infty),
\end{equation}
because the tail of the finite integral $D$ tends to zero.

On the finite interval $[R_0,S]$, the product rule yields
\begin{equation}
\frac{d}{dr}\left(f(r)^2r^{\alpha-1}\right)
=2f(r)f'(r)r^{\alpha-1}
+(\alpha-1)f(r)^2r^{\alpha-2}.
\end{equation}
Integration therefore produces the exact identity
\begin{equation}\label{ch13:equation:hardy_finite_interval_identity}
(\alpha-1)L_S+2\int_{R_0}^Sff'r^{\alpha-1}dr
=f(S)^2S^{\alpha-1}-f(R_0)^2R_0^{\alpha-1}.
\end{equation}
Moreover, we have:
\begin{equation}\label{ch13:equation:hardy_cross_cauchy_schwarz}
\begin{aligned}
2\left|\int_{R_0}^Sff'r^{\alpha-1}dr\right|
&=2\left|\int_{R_0}^S(fr^{(\alpha-2)/2})(f'r^{\alpha/2})dr\right|\\
&\le2L_S^{1/2}D_S^{1/2}
\le2L_S^{1/2}D^{1/2}.
\end{aligned}
\end{equation}
Dropping the nonpositive term $-f(R_0)^2R_0^{\alpha-1}$ from the right-hand side of \eqref{ch13:equation:hardy_finite_interval_identity} and applying \eqref{ch13:equation:hardy_cross_cauchy_schwarz} give
\begin{equation}\label{ch13:equation:hardy_apriori_finiteness_inequality}
(\alpha-1)L_S
\le f(S)^2S^{\alpha-1}+2L_S^{1/2}D^{1/2}.
\end{equation}
This inequality proves that $L_S$ remains bounded. Otherwise there would be $S_j\to\infty$ with $L_{S_j}\to\infty$, and division by $L_{S_j}$ would imply
\begin{equation}
0<\alpha-1
\le\frac{f(S_j)^2S_j^{\alpha-1}}{L_{S_j}}
+\frac{2D^{1/2}}{L_{S_j}^{1/2}}
\longrightarrow0,
\end{equation}
a contradiction. Hence the monotone limit
\begin{equation}
L:=\lim_{S\to\infty}L_S
=\int_{R_0}^{\infty}f^2r^{\alpha-2}dr
\end{equation}
is finite. The cross term is now absolutely integrable because
\begin{equation}
\int_{R_0}^{\infty}|ff'|r^{\alpha-1}dr
\le L^{1/2}D^{1/2}<+\infty .
\end{equation}
Consequently, taking $S\to\infty$ in \eqref{ch13:equation:hardy_finite_interval_identity} and using \eqref{ch13:equation:hardy_boundary_vanishes} give
\begin{equation}
(\alpha-1)L+2\int_{R_0}^{\infty}ff'r^{\alpha-1}dr
=-f(R_0)^2R_0^{\alpha-1}\le0 .
\end{equation}
It follows that
\begin{equation}
(\alpha-1)L
\le2\left|\int_{R_0}^{\infty}ff'r^{\alpha-1}dr\right|
\le2L^{1/2}D^{1/2}.
\end{equation}
If $L=0$, there is nothing to prove. If $L>0$, division by $L^{1/2}$ yields
\begin{equation}
\sqrt L\le\frac2{\alpha-1}\sqrt D,
\qquad
L\le\frac4{(\alpha-1)^2}D,
\end{equation}
which is exactly the one-dimensional estimate. This argument includes both compactly supported $f$ and the stated extension with $f(r)\to0$ and $D<+\infty$; no finiteness of $L$ has been assumed in advance.

For the manifold conversion, set
\begin{equation}\label{ch13:equation:manifold_hardy_alpha_choice}
\alpha=m-2\delta-1>1,
\qquad
K_\alpha=\frac4{(\alpha-1)^2}
=\frac4{(m-2\delta-2)^2}.
\end{equation}
For each fixed angular variable $\sigma\in\mathcal S$, define
\begin{equation}\label{ch13:equation:manifold_hardy_direction_profile}
f_\sigma(r)=\psi(\Phi(r,\sigma)).
\end{equation}
The normal polar condition identifies the parameter derivative with the Riemannian radial derivative:
\begin{equation}\label{ch13:equation:manifold_hardy_parameter_derivative_identity}
\begin{aligned}
\partial_rf_\sigma(r)
&=d\psi_{\Phi(r,\sigma)}\bigl(d\Phi_{(r,\sigma)}(\partial_r)\bigr)\\
&=d\psi_{\Phi(r,\sigma)}\bigl((\nabla r)_{\Phi(r,\sigma)}\bigr)
=\langle\nabla\psi,\nabla r\rangle_{\Phi(r,\sigma)} .
\end{aligned}
\end{equation}
In particular, no additional radial-speed factor is hidden in the change of variables.
Compactness of $\operatorname{supp}\psi$ in $\mathcal E$ makes $\Phi^{-1}(\operatorname{supp}\psi)$ compact in $(R_0,\infty)\times\mathcal S$. The radial coordinate is continuous on this compact set and therefore attains a finite maximum $R_1>R_0$. Hence
\begin{equation}
f_\sigma(r)=\psi(\Phi(r,\sigma))=0
\qquad(r\ge R_1,\ \sigma\in\mathcal S).
\end{equation}
Consequently, the one-dimensional result applies uniformly in the angular variable. Define
\begin{equation}\label{ch13:equation:manifold_hardy_direction_AD}
\begin{aligned}
A_\sigma&=\int_{R_0}^{\infty}f_\sigma(r)^2r^{m-2\delta-3}dr,\\
D_\sigma&=\int_{R_0}^{\infty}|\partial_rf_\sigma(r)|^2r^{m-2\delta-1}dr .
\end{aligned}
\end{equation}
The one-dimensional estimate with $\alpha=m-2\delta-1$ yields
\begin{equation}\label{ch13:equation:manifold_hardy_direction_estimate}
0\le A_\sigma\le K_\alpha D_\sigma .
\end{equation}
Integration over $\mathcal S$ preserves the inequality:
\begin{equation}\label{ch13:equation:manifold_hardy_angular_integration}
0\le\int_{\mathcal S}A_\sigma d\sigma
\le K_\alpha\int_{\mathcal S}D_\sigma d\sigma .
\end{equation}
The two sides must now be converted with the Jacobian bounds in the correct directions. First, we have:
\begin{equation}\label{ch13:equation:manifold_hardy_left_conversion}
\begin{aligned}
L_\mathcal E
&:=\int_{\mathcal E}\psi^2r^{-2\delta-2}dV\\
&=\int_{\mathcal S}\int_{R_0}^{\infty}
f_\sigma(r)^2r^{-2\delta-2}\theta(r,\sigma)dr\,d\sigma\\
&\le C_*\int_{\mathcal S}\int_{R_0}^{\infty}
f_\sigma(r)^2r^{m-2\delta-3}dr\,d\sigma
=C_*\int_{\mathcal S}A_\sigma d\sigma .
\end{aligned}
\end{equation}
Second, the lower Jacobian bound is the one needed on the derivative side:
\begin{equation}\label{ch13:equation:manifold_hardy_radial_derivative_conversion}
\begin{aligned}
D_{\mathcal E,\mathrm{rad}}
&:=\int_{\mathcal E}|\langle\nabla\psi,\nabla r\rangle|^2r^{-2\delta}dV\\
&=\int_{\mathcal S}\int_{R_0}^{\infty}
|\partial_rf_\sigma(r)|^2r^{-2\delta}\theta(r,\sigma)dr\,d\sigma\\
&\ge c_*\int_{\mathcal S}\int_{R_0}^{\infty}
|\partial_rf_\sigma(r)|^2r^{m-2\delta-1}dr\,d\sigma
=c_*\int_{\mathcal S}D_\sigma d\sigma .
\end{aligned}
\end{equation}
Combining \eqref{ch13:equation:manifold_hardy_angular_integration}--\eqref{ch13:equation:manifold_hardy_radial_derivative_conversion} yields
\begin{equation}\label{ch13:equation:manifold_hardy_before_gradient}
L_\mathcal E
\le C_*K_\alpha\int_{\mathcal S}D_\sigma d\sigma
\le\frac{C_*K_\alpha}{c_*}D_{\mathcal E,\mathrm{rad}} .
\end{equation}
Finally, equation~\eqref{ch13:equation:manifold_hardy_parameter_derivative_identity}, $|\nabla r|=1$, and Cauchy--Schwarz yield
\begin{equation}\label{ch13:equation:manifold_hardy_radial_full_gradient}
|\partial_rf_\sigma(r)|^2
=|\langle\nabla\psi,\nabla r\rangle|^2
\le|\nabla\psi|^2|\nabla r|^2
=|\nabla\psi|^2
\end{equation}
at $\Phi(r,\sigma)$, and therefore
\begin{equation}\label{ch13:equation:manifold_hardy_final_constant}
L_\mathcal E
\le\frac{4C_*}{c_*(m-2\delta-2)^2}
\int_{\mathcal E}|\nabla\psi|^2r^{-2\delta}dV .
\end{equation}
All integrals are finite because $\psi$ has compact support in the smooth exterior domain. The upper Jacobian bound controls the left-hand side, whereas the lower bound controls the return from the Euclidean radial derivative integral to the manifold derivative integral; the two bounds play different roles and cannot be replaced by Bishop--Gromov alone.
\end{proof}
\begin{remark}
The Jacobian comparison is used here only for the radial conversion in the proof of Proposition~\ref{ch13:lemma:weighted_hardy_lemma25}; its geometric hypothesis remains independent of nonnegative Ricci curvature.
\end{remark}

\begin{proposition}\label{ch13:lemma:besicovitch_covering_count_lemma26}
Suppose $0<r<R$ and $B_r(x_i)$, $i=1,\dots,N$, are pairwise disjoint balls contained in $B_R$, and $\operatorname{Vol}B_r(x_i)\ge\nu r^m$ for every $i$. If $\operatorname{Vol}B_R\le C_0R^m$, then $N\le(C_0/\nu)(R/r)^m$.
\end{proposition}
\begin{proof}
Set $U=\bigcup_{i=1}^NB_r(x_i)$. Pairwise disjointness and countable additivity of the volume measure give
\begin{equation}
\operatorname{Vol}U
=\sum_{i=1}^N\operatorname{Vol}B_r(x_i)
\ge\sum_{i=1}^N\nu r^m
=N\nu r^m .
\end{equation}
On the other hand, $B_r(x_i)\subset B_R$ for every $i$, hence $U\subset B_R$ and monotonicity of volume yields
\begin{equation}
\operatorname{Vol}U\le\operatorname{Vol}B_R\le C_0R^m .
\end{equation}
Combining the lower and upper estimates yields
\begin{equation}
N\nu r^m\le\operatorname{Vol}U\le C_0R^m .
\end{equation}
Since $\nu>0$ and $r>0$, division by $\nu r^m$ is legitimate and yields
\begin{equation}
N\le\frac{C_0R^m}{\nu r^m}
=\frac{C_0}{\nu}\left(\frac Rr\right)^m .
\end{equation}
This proves the asserted bound for the nonnegative integer $N$.
\end{proof}
\begin{remark}
The lower volume bound on each small ball is essential to this counting argument; disjointness and an upper bound for $\operatorname{Vol}B_R$ alone do not provide the stated cardinality control.
\end{remark}

\begin{proposition}\label{ch13:lemma:double_cutoff_gradient_support_lemma27}
Let $u\in W^{1,2}_{\mathrm{loc}}(M,N)$, set $w_\delta(x):=r(x)^{-2\delta}$ for $\delta\ge0$, let $R^\gamma>2R$, and let $\Psi_R=\eta_R\zeta_R$ be as in Definition~\ref{ch13:definition:double_layer_cutoff_eta_zeta_psi}. Then $\Psi_R=\eta_R$, $\operatorname{supp}\Psi_R\subset\overline B_{2R}$, and
\[
|\nabla\Psi_R|^2
=\zeta_R^2|\nabla\eta_R|^2+\eta_R^2|\nabla\zeta_R|^2
=|\nabla\eta_R|^2
\]
almost everywhere. In particular $\eta_R\nabla\zeta_R=0$, although the outer factor alone has support in $\overline B_{2R^\gamma}$. Moreover, for every $\delta\ge0$, one has:
\[
\int_M\eta_R^2|\nabla\zeta_R|^2w_\delta|du|^2dV=0,
\]
and
\[
\int_M|\nabla\Psi_R|^2w_\delta|du|^2dV
\le C_\rho^2R^{-2}
\int_{B_{2R}\setminus B_R}w_\delta|du|^2dV .
\]
For each fixed $x$, $\Psi_R(x)=1$ whenever $R>r(x)$.
\end{proposition}
\begin{proof}
Write the two radial profiles explicitly:
\[
\eta_R(x)=\rho\left(\frac{r(x)}R\right),
\qquad
\zeta_R(x)=\rho\left(\frac{r(x)}{R^\gamma}\right).
\]
If $\eta_R(x)\ne0$, then $r(x)<2R$. The admissibility condition $R^\gamma>2R$ yields $r(x)<R^\gamma$, and hence $\zeta_R(x)=1$. Therefore $\eta_R\zeta_R=\eta_R$ on $\{\eta_R\ne0\}$; on $\{\eta_R=0\}$ the same identity is immediate. Thus $\Psi_R=\eta_R$ everywhere, and its support is contained in $\overline B_{2R}$. The outer support $\overline B_{2R^\gamma}$ does not remain as the support of the product.

The chain rule for the Lipschitz distance function yields
\begin{equation}\label{ch13:equation:zero_tail_exact_gradients}
\nabla\eta_R=R^{-1}\rho'(r/R)\nabla r,
\qquad
\nabla\zeta_R=R^{-\gamma}\rho'(r/R^\gamma)\nabla r
\end{equation}
almost everywhere. The first expression can be nonzero only when $R<r<2R$, and the second only when $R^\gamma<r<2R^\gamma$. These intervals are disjoint because $2R<R^\gamma$. Consequently,
\[
\langle\nabla\eta_R,\nabla\zeta_R\rangle
=R^{-1-\gamma}\rho'(r/R)\rho'(r/R^\gamma)|\nabla r|^2=0
\]
almost everywhere. More strongly, on $\{r>R^\gamma\}$, where the second derivative may be nonzero, one has $r>2R$ and hence $\eta_R=0$; therefore $\eta_R\nabla\zeta_R=0$ almost everywhere.

The product rule and the preceding identities yield
\[
\begin{aligned}
|\nabla\Psi_R|^2
&=\zeta_R^2|\nabla\eta_R|^2
+2\eta_R\zeta_R\langle\nabla\eta_R,\nabla\zeta_R\rangle
+\eta_R^2|\nabla\zeta_R|^2\\
&=\zeta_R^2|\nabla\eta_R|^2+\eta_R^2|\nabla\zeta_R|^2 .
\end{aligned}
\]
Wherever $|\nabla\eta_R|\ne0$, one has $R<r<2R<R^\gamma$ and hence $\zeta_R=1$; wherever $|\nabla\zeta_R|\ne0$, one has $\eta_R=0$. Thus the last expression is exactly $|\nabla\eta_R|^2$, not merely an upper bound. On each annulus where the following integrands can be nonzero, $r$ is bounded above and bounded below away from zero; hence $w_\delta=r^{-2\delta}$ is bounded there, while $|du|^2$ is locally integrable by hypothesis. Squaring $\eta_R\nabla\zeta_R=0$ and integrating therefore yields
\[
\int_M\eta_R^2|\nabla\zeta_R|^2w_\delta|du|^2dV=0 .
\]

For the remaining term, \eqref{ch13:equation:zero_tail_exact_gradients}, $|\nabla r|=1$ almost everywhere, and $|\rho'|\le C_\rho$ imply
\[
|\nabla\eta_R|^2\le C_\rho^2R^{-2},
\qquad
\operatorname{supp}|\nabla\eta_R|\subset\overline B_{2R}\setminus B_R .
\]
Therefore
\[
\begin{aligned}
\int_M|\nabla\Psi_R|^2w_\delta|du|^2dV
&=\int_M|\nabla\eta_R|^2w_\delta|du|^2dV\\
&\le C_\rho^2R^{-2}
\int_{B_{2R}\setminus B_R}w_\delta|du|^2dV .
\end{aligned}
\]
Finally, if $R>r(x)$, then $r(x)<R<R^\gamma$; consequently, both profiles equal one and $\Psi_R(x)=1$. This eventual-value property does not require or imply monotonicity in $R$.
\end{proof}

\begin{proposition}\label{ch13:lemma:singularity_weighted_lower_integral_lemma28}
Let $m\ge2$, $a\in\mathbb R$, and let $u(x)=u_0(x/|x|)$ be a smooth zero-homogeneous map on an $m$-dimensional Euclidean cone with compact smooth link $\Sigma$. Set
\[
c_\Sigma=\int_\Sigma|d_\Sigma u_0|^2d\sigma .
\]
For every $0<\rho<R$, one has:
\[
\int_{B_R\setminus B_\rho}|x|^{-a}|du|^2dx
=c_\Sigma\int_\rho^Rr^{m-3-a}dr .
\]
More explicitly, if $a\ne m-2$, this integral equals
\[
c_\Sigma\frac{R^{m-2-a}-\rho^{m-2-a}}{m-2-a},
\]
whereas if $a=m-2$, it equals $c_\Sigma\log(R/\rho)$. If $c_\Sigma>0$, the integral down to the vertex is finite exactly when $a<m-2$, and the integral out to infinity is finite exactly when $a>m-2$; at $a=m-2$, both endpoint limits diverge logarithmically.
\end{proposition}
\begin{proof}
In turn, we write $x=r\sigma$, where $r=|x|$ and $\sigma\in\Sigma$. Zero homogeneity means
\begin{equation}\label{ch13:equation:zero_homogeneous_map_definition_recheck}
u(r\sigma)=u_0(\sigma),
\qquad
\partial_ru(r\sigma)=0 .
\end{equation}
The cone metric and its volume element are
\begin{equation}\label{ch13:equation:zero_homogeneous_cone_metric}
g=dr^2+r^2g_\Sigma,
\qquad
\sqrt{\det g}=r^{m-1}\sqrt{\det g_\Sigma},
\qquad
dx=r^{m-1}dr\,d\sigma .
\end{equation}
To compute the differential norm without mixing the two link metrics, choose a local $g_\Sigma$-orthonormal frame $E_1,\ldots,E_{m-1}$ on $\Sigma$. Then
\begin{equation}
e_0=\partial_r,
\qquad
e_a=r^{-1}E_a\quad(1\le a\le m-1)
\end{equation}
form a local $g$-orthonormal frame. Zero homogeneity yields
\begin{equation}
du(e_0)=\partial_ru=0,
\qquad
du(e_a)=r^{-1}d_\Sigma u_0(E_a).
\end{equation}
Consequently,
\begin{equation}\label{ch13:equation:zero_homogeneous_gradient_scaling}
\begin{aligned}
|du(r\sigma)|^2
&=|du(e_0)|^2+\sum_{a=1}^{m-1}|du(e_a)|^2\\
&=0+r^{-2}\sum_{a=1}^{m-1}|d_\Sigma u_0(E_a)|^2
=r^{-2}|d_\Sigma u_0(\sigma)|^2 .
\end{aligned}
\end{equation}
Consequently,
\begin{equation}\label{ch13:equation:zero_homogeneous_weighted_integrand}
|x|^{-a}|du(x)|^2dx
=r^{-a}r^{-2}|d_\Sigma u_0(\sigma)|^2r^{m-1}dr\,d\sigma
=r^{m-3-a}|d_\Sigma u_0(\sigma)|^2dr\,d\sigma .
\end{equation}
The integrand is nonnegative; consequently, Tonelli's theorem permits separation of the radial and angular integrals:
\begin{equation}\label{ch13:equation:zero_homogeneous_tonelli}
\begin{aligned}
\int_{B_R\setminus B_\rho}|x|^{-a}|du|^2dx
&=\int_\rho^R\int_\Sigma
r^{m-3-a}|d_\Sigma u_0(\sigma)|^2d\sigma\,dr\\
&=c_\Sigma\int_\rho^Rr^{m-3-a}dr .
\end{aligned}
\end{equation}
If $a\ne m-2$, then $m-2-a\ne0$ and direct integration yields
\begin{equation}\label{ch13:equation:zero_homogeneous_noncritical_radial}
\int_\rho^Rr^{m-3-a}dr
=\left[\frac{r^{m-2-a}}{m-2-a}\right]_\rho^R
=\frac{R^{m-2-a}-\rho^{m-2-a}}{m-2-a}.
\end{equation}
If $a=m-2$, the exponent is $m-3-a=-1$, and hence
\begin{equation}\label{ch13:equation:zero_homogeneous_critical_radial}
\int_\rho^Rr^{m-3-a}dr
=\int_\rho^R\frac{dr}r
=\log R-\log\rho
=\log\frac R\rho .
\end{equation}
These are the two asserted exact formulas.

For the endpoint criteria, suppose $c_\Sigma>0$ and put $s=m-2-a$. At the vertex, fix $R$ and let $\rho\downarrow0$. If $s>0$, then
\begin{equation}\label{ch13:equation:zero_homogeneous_vertex_finite}
\int_\rho^Rr^{s-1}dr
=\frac{R^s-\rho^s}{s}
\longrightarrow\frac{R^s}{s}<+\infty .
\end{equation}
If $s=0$, the critical formula yields
\begin{equation}
\lim_{\rho\downarrow0}\int_\rho^Rr^{-1}dr
=\lim_{\rho\downarrow0}\log\frac R\rho=+\infty .
\end{equation} If $s<0$, rewrite the same formula as
\begin{equation}\label{ch13:equation:zero_homogeneous_vertex_divergence}
\int_\rho^Rr^{s-1}dr
=\frac{\rho^s-R^s}{-s}
\longrightarrow+\infty
\qquad(\rho\downarrow0),
\end{equation}
because $\rho^s\to+\infty$. Thus vertex finiteness is equivalent to $s>0$, namely $a<m-2$.

At infinity, fix $\rho$ and let $R\to\infty$. If $s<0$, then $R^s\to0$ and
\begin{equation}\label{ch13:equation:zero_homogeneous_infinity_finite}
\int_\rho^Rr^{s-1}dr
=\frac{R^s-\rho^s}{s}
=\frac{\rho^s-R^s}{-s}
\longrightarrow\frac{\rho^s}{-s}<+\infty .
\end{equation}
If $s=0$, with the lower limit $\rho$ fixed, the following holds:
\begin{equation}
\lim_{R\to\infty}\int_\rho^Rr^{-1}dr
=\lim_{R\to\infty}\log\frac R\rho=+\infty .
\end{equation} If $s>0$, then $R^s\to+\infty$ and the noncritical formula diverges. Thus exterior finiteness is equivalent to $s<0$, namely $a>m-2$. The critical case $s=0$ is exactly $a=m-2$, for which \eqref{ch13:equation:zero_homogeneous_critical_radial} proves divergence at both ends.
\end{proof}

\begin{proposition}\label{ch13:lemma:singularity_weighted_upper_integral_lemma29}
Let $R_0>0$, $A\ge0$, and $a,\beta\in\mathbb R$. Suppose that $u$ is smooth on $\mathbb R^m\setminus B_{R_0}$ and
\[
|du(x)|^2\le A|x|^{-\beta}
\qquad(|x|\ge R_0).
\]
Then
\[
\int_{\mathbb R^m\setminus B_{R_0}}|x|^{-a}|du|^2dx
\le A|\mathbb S^{m-1}|\int_{R_0}^{\infty}r^{m-1-a-\beta}dr .
\]
If $a+\beta-m>0$, the integral is finite and satisfies the explicit bound
\[
\int_{\mathbb R^m\setminus B_{R_0}}|x|^{-a}|du|^2dx
\le\frac{A|\mathbb S^{m-1}|R_0^{m-a-\beta}}{a+\beta-m}.
\]
If $a+\beta-m\le0$, the displayed radial majorant diverges.
\end{proposition}
\begin{proof}
If $A=0$, the pointwise hypothesis forces $|du|=0$ throughout the exterior; consequently, the actual weighted integral is zero and the finite bound is immediate. The divergence assertions below concern the displayed radial integral itself, independently of the value of $A$. For the nontrivial majorization argument, assume $A>0$ and set
\begin{equation}\label{ch13:equation:exterior_majorant_region}
\mathcal E_{R_0}=\mathbb R^m\setminus B_{R_0},
\qquad
F(x)=|x|^{-a}|du(x)|^2 .
\end{equation}
The pointwise hypothesis yields
\begin{equation}\label{ch13:equation:exterior_majorant_pointwise}
0\le F(x)\le A|x|^{-a-\beta}
\qquad(x\in\mathcal E_{R_0}).
\end{equation}
Polar coordinates $x=r\sigma$ give
\begin{equation}\label{ch13:equation:exterior_majorant_polar_measure}
dx=r^{m-1}dr\,d\sigma,
\qquad
|x|^{-a-\beta}dx=r^{m-1-a-\beta}dr\,d\sigma .
\end{equation}
Because both sides of \eqref{ch13:equation:exterior_majorant_pointwise} are nonnegative, Tonelli's theorem yields
\begin{equation}\label{ch13:equation:exterior_majorant_tonelli}
\begin{aligned}
\int_{\mathcal E_{R_0}}F(x)dx
&\le A\int_{R_0}^{\infty}\int_{\mathbb S^{m-1}}
r^{m-1-a-\beta}d\sigma\,dr\\
&=A|\mathbb S^{m-1}|\int_{R_0}^{\infty}r^{m-1-a-\beta}dr .
\end{aligned}
\end{equation}
This is the first conclusion, including the possibility that either side is infinite.

To evaluate the majorant, define
\begin{equation}\label{ch13:equation:exterior_majorant_kappa}
\kappa=a+\beta-m .
\end{equation}
Then the radial exponent satisfies
\begin{equation}\label{ch13:equation:exterior_majorant_exponent}
m-1-a-\beta=-1-\kappa .
\end{equation}
For a finite truncation $S>R_0$ and $\kappa\ne0$, one has:
\begin{equation}\label{ch13:equation:exterior_majorant_finite_integral}
\int_{R_0}^{S}r^{-1-\kappa}dr
=\left[\frac{r^{-\kappa}}{-\kappa}\right]_{R_0}^{S}
=\frac{R_0^{-\kappa}-S^{-\kappa}}{\kappa}.
\end{equation}
If $\kappa>0$, then $S^{-\kappa}\to0$ as $S\to\infty$, and monotone convergence for the nonnegative integrand yields
\begin{equation}\label{ch13:equation:exterior_majorant_convergent_integral}
\int_{R_0}^{\infty}r^{-1-\kappa}dr
=\frac{R_0^{-\kappa}}{\kappa}<+\infty .
\end{equation}
Substitution into \eqref{ch13:equation:exterior_majorant_tonelli} proves
\begin{equation}\label{ch13:equation:exterior_majorant_final_bound}
\int_{\mathcal E_{R_0}}|x|^{-a}|du|^2dx
\le\frac{A|\mathbb S^{m-1}|R_0^{-\kappa}}{\kappa}
=\frac{A|\mathbb S^{m-1}|R_0^{m-a-\beta}}{a+\beta-m}.
\end{equation}
If $\kappa=0$, the truncated radial integral is instead
\begin{equation}\label{ch13:equation:exterior_majorant_log_divergence}
\int_{R_0}^{S}\frac{dr}r=\log\frac S{R_0}\longrightarrow+\infty .
\end{equation}
If $\kappa<0$, then $-\kappa>0$ and
\begin{equation}\label{ch13:equation:exterior_majorant_power_divergence}
\int_{R_0}^{S}r^{-1-\kappa}dr
=\frac{S^{-\kappa}-R_0^{-\kappa}}{-\kappa}
\longrightarrow+\infty .
\end{equation}
Thus the radial majorant is finite exactly when $\kappa>0$.
\end{proof}
\begin{remark}
The divergence conclusions in Proposition~\ref{ch13:lemma:singularity_weighted_upper_integral_lemma29} concern only the displayed radial majorant. A smaller actual $|du|^2$ may produce a finite integral even when the pointwise upper bound itself is not integrable.
\end{remark}

We use the following form of the result in \cite[Proposition~2.2]{ch12:LinWangStable2006}.
\begin{proposition}\label{ch13:corollary:bochner_harmonic_map}
If $\operatorname{Ric}_M\ge0$ and $K_N\le0$, then every smooth harmonic map $u:M\to N$ satisfies
\[
\Delta e(u)\ge|\nabla du|^2 .
\]
\end{proposition}
\begin{remark}\label{ch13:remark:bochner_harmonic_map_scope}
The sign consequence follows from the standard harmonic-map Bochner identity, specialized in the spherical case in \cite[Proposition~2.2]{ch12:LinWangStable2006}. For an arbitrary target-curvature upper bound $K_0$, the curvature sum must be retained; the displayed inequality uses both curvature hypotheses.
\end{remark}

\begin{corollary}\label{ch13:corollary:annulus_volume_bound}
Let $(M^m,g)$ be a complete, boundaryless Riemannian manifold with $\operatorname{Ric}_M\ge0$, let $R>0$, and suppose $R^\gamma>2R$. Then
\[
\operatorname{Vol}(B_{2R}\setminus B_R)\le2^m\omega_mR^m,
\qquad
\operatorname{Vol}(B_{2R^\gamma}\setminus B_{R^\gamma})\le2^m\omega_mR^{m\gamma}.
\]
\end{corollary}
\begin{proof}
The inclusions
\[
B_{2R}\setminus B_R\subset B_{2R},
\qquad
B_{2R^\gamma}\setminus B_{R^\gamma}\subset B_{2R^\gamma}
\]
and monotonicity of the Riemannian volume measure give
\[
\operatorname{Vol}(B_{2R}\setminus B_R)
\le\operatorname{Vol}(B_{2R}),
\qquad
\operatorname{Vol}(B_{2R^\gamma}\setminus B_{R^\gamma})
\le\operatorname{Vol}(B_{2R^\gamma}).
\]
Applying Bishop--Gromov comparison \cite[Theorem~5.3]{ch12:BallmannRiccatiNotes} first at radius $2R$ and then at radius $2R^\gamma$ yields
\[
\operatorname{Vol}(B_{2R})\le\omega_m(2R)^m
=2^m\omega_mR^m
\]
and
\[
\operatorname{Vol}(B_{2R^\gamma})
\le\omega_m(2R^\gamma)^m
=2^m\omega_m(R^\gamma)^m
=2^m\omega_mR^{m\gamma}.
\]
The exponent $\gamma$ therefore occurs only in $(R^\gamma)^m=R^{m\gamma}$; the factor arising from the outer radius $2R^\gamma$ is $2^m$, not $2^{m\gamma}$. Combining the two chains of inequalities proves both asserted bounds.
\end{proof}

\begin{corollary}\label{ch13:corollary:psi_gradient_square_decomp}
If $R^\gamma>2R$, then the product cutoff satisfies
\[
|\nabla\Psi_R|^2=\zeta_R^2|\nabla\eta_R|^2+\eta_R^2|\nabla\zeta_R|^2
=|\nabla\eta_R|^2 .
\]
\end{corollary}
\begin{proof}
The Lipschitz product rule yields
\begin{equation}
\nabla\Psi_R=\zeta_R\nabla\eta_R+\eta_R\nabla\zeta_R
\qquad\text{almost everywhere}.
\end{equation}
Expanding the squared norm yields
\begin{equation}
|\nabla\Psi_R|^2
=\zeta_R^2|\nabla\eta_R|^2
+2\eta_R\zeta_R\langle\nabla\eta_R,\nabla\zeta_R\rangle
+\eta_R^2|\nabla\zeta_R|^2 .
\end{equation}
By Proposition~\ref{ch13:lemma:double_cutoff_gradient_support_lemma27}, the two gradient supports are disjoint and
\begin{equation}
\langle\nabla\eta_R,\nabla\zeta_R\rangle=0,
\qquad
\eta_R\nabla\zeta_R=0
\qquad\text{almost everywhere}.
\end{equation}
Moreover, on $\operatorname{supp}\nabla\eta_R$ one has $R<r<2R<R^\gamma$, and hence $\zeta_R=1$. Substitution of these three pointwise identities yields
\begin{equation}
\zeta_R^2|\nabla\eta_R|^2=|\nabla\eta_R|^2,
\qquad
\eta_R^2|\nabla\zeta_R|^2=0,
\end{equation}
and therefore
\begin{equation}
|\nabla\Psi_R|^2
=|\nabla\eta_R|^2+0+0
=|\nabla\eta_R|^2 .
\end{equation}
\end{proof}
\begin{remark}
The cross term and the entire outer product term vanish in the zero-tail model. This algebraic fact is not a far-field energy estimate.
\end{remark}

\begin{corollary}\label{ch13:corollary:spherical_eigenvalue_inequality}
For $u=r^{-\beta}\phi$, where $\phi$ is a nonzero smooth function on $\Sigma$ satisfying $\Delta_\Sigma\phi=\lambda\phi$ for the same Laplace--Beltrami sign convention, one has:
\[
\Delta_gu=r^{-\beta-2}\left[\beta(\beta+2-m)+\lambda\right]\phi .
\]
Thus harmonicity requires $\lambda=\beta(m-2-\beta)$. If $m>2$ and $\beta=2/(m-2)$, then
\[
\lambda=2-\frac4{(m-2)^2}.
\]
In particular $\lambda=-2$ for $m=3$ and $\lambda=1$ for $m=4$; the value is not zero at $m=4$.
\end{corollary}
\begin{proof}
On the $m$-dimensional cone $dr^2+r^2g_\Sigma$, write $G=\det g_\Sigma$ in a local link chart. Since
\begin{equation}
\det g=r^{2(m-1)}G,
\qquad
\sqrt{\det g}=r^{m-1}\sqrt G,
\end{equation}
the divergence-form Laplacian with $\Delta=\operatorname{div}\nabla$ expands as
\begin{equation}
\begin{aligned}
\Delta_gu
&=\frac1{r^{m-1}\sqrt G}\partial_r
\left(r^{m-1}\sqrt G\,\partial_ru\right)
+\frac1{r^2}\Delta_\Sigma u\\
&=\partial_{rr}u+\frac{m-1}{r}\partial_ru+r^{-2}\Delta_\Sigma u .
\end{aligned}
\end{equation}
For a function $u=r^{-\beta}\phi$ with $\phi$ independent of $r$, this becomes
\begin{equation}\label{ch13:equation:cone_spectral_laplacian}
\Delta_g(r^{-\beta}\phi)
=\partial_{rr}(r^{-\beta})\phi
+\frac{m-1}{r}\partial_r(r^{-\beta})\phi
+r^{-\beta-2}\Delta_\Sigma\phi .
\end{equation}
For the radial factor $r^{-\beta}$, direct differentiation yields
\begin{equation}\label{ch13:equation:cone_spectral_first_derivative}
\partial_rr^{-\beta}=-\beta r^{-\beta-1},
\end{equation}
and
\begin{equation}\label{ch13:equation:cone_spectral_second_derivative}
\partial_{rr}r^{-\beta}
=-\beta(-\beta-1)r^{-\beta-2}
=\beta(\beta+1)r^{-\beta-2}.
\end{equation}
The first-order term in the cone Laplacian is therefore
\begin{equation}\label{ch13:equation:cone_spectral_first_order_term}
\frac{m-1}{r}\partial_rr^{-\beta}
=-(m-1)\beta r^{-\beta-2}.
\end{equation}
Adding the two radial contributions yields
\begin{equation}\label{ch13:equation:cone_spectral_radial_sum}
\begin{aligned}
&\partial_{rr}r^{-\beta}+\frac{m-1}{r}\partial_rr^{-\beta}\\
&\quad=\left[\beta(\beta+1)-(m-1)\beta\right]r^{-\beta-2}
=\beta(\beta+2-m)r^{-\beta-2}.
\end{aligned}
\end{equation}
Since $\phi$ is independent of $r$ and $\Delta_\Sigma\phi=\lambda\phi$, the following holds:
\begin{equation}\label{ch13:equation:cone_spectral_angular_term}
r^{-2}\Delta_\Sigma(r^{-\beta}\phi)
=r^{-\beta-2}\Delta_\Sigma\phi
=\lambda r^{-\beta-2}\phi .
\end{equation}
Combining \eqref{ch13:equation:cone_spectral_radial_sum} and \eqref{ch13:equation:cone_spectral_angular_term} proves
\begin{equation}\label{ch13:equation:cone_spectral_full_formula}
\Delta_g(r^{-\beta}\phi)
=r^{-\beta-2}\left[\beta(\beta+2-m)+\lambda\right]\phi .
\end{equation}
Because $r^{-\beta-2}>0$ and $\phi$ is not identically zero, vanishing of the left-hand side is equivalent to
\begin{equation}\label{ch13:equation:cone_spectral_harmonic_condition}
\beta(\beta+2-m)+\lambda=0
\quad\Longleftrightarrow\quad
\lambda=\beta(m-2-\beta).
\end{equation}

Now take $m>2$ and $\beta=2/(m-2)$. Then
\begin{equation}\label{ch13:equation:cone_spectral_beta_choice}
m-2-\beta=m-2-\frac2{m-2},
\end{equation}
and substitution into \eqref{ch13:equation:cone_spectral_harmonic_condition} yields
\begin{equation}\label{ch13:equation:cone_spectral_special_lambda}
\begin{aligned}
\lambda
&=\frac2{m-2}\left(m-2-\frac2{m-2}\right)\\
&=2-\frac4{(m-2)^2}.
\end{aligned}
\end{equation}
For $m=3$, $\beta=2$ and
\begin{equation}\label{ch13:equation:cone_spectral_m3}
\lambda=2-4=-2 .
\end{equation}
For $m=4$, $\beta=1$ and
\begin{equation}\label{ch13:equation:cone_spectral_m4}
\lambda=2-\frac4{2^2}=1 .
\end{equation}
Thus the value at $m=4$ is one, not zero, and both numerical statements follow directly from the general formula.
\end{proof}

\begin{proposition}\label{ch13:corollary:heuristic_optimal_dim_bound}
Let $H$ be locally bounded, nondecreasing, and locally absolutely continuous on the radial interval under consideration.
\begin{enumerate}
\item If $0<r_0<1$, $\varepsilon>0$, and
\[
\mathcal W_0^\varepsilon:=\int_0^{r_0}H'(r)|\log r|^{1+\varepsilon}dr<+\infty,
\]
then the isolated-end Dini integral is finite and
\[
\left(\int_0^{r_0}\sqrt{H'(r)/r}\,dr\right)^2
\le\frac{\mathcal W_0^\varepsilon}{\varepsilon|\log r_0|^\varepsilon}.
\]
\item If $r_0>1$, $\varepsilon>0$, and
\[
\mathcal W_\infty^\varepsilon:=\int_{r_0}^{\infty}H'(r)(\log r)^{1+\varepsilon}dr<+\infty,
\]
then the infinite-end Dini integral is finite and
\[
\left(\int_{r_0}^{\infty}\sqrt{H'(r)/r}\,dr\right)^2
\le\frac{\mathcal W_\infty^\varepsilon}{\varepsilon(\log r_0)^\varepsilon}.
\]
\end{enumerate}
Moreover, these estimates have localized tail forms. If
\[
\mathcal W_0^\varepsilon(r):=\int_0^rH'(s)|\log s|^{1+\varepsilon}ds,
\qquad
\mathcal W_\infty^\varepsilon(R):=\int_R^\infty H'(s)(\log s)^{1+\varepsilon}ds,
\]
then, whenever the corresponding total weighted integral is finite, one has:
\[
\left(\int_0^r\sqrt{H'(s)/s}\,ds\right)^2
\le\frac{\mathcal W_0^\varepsilon(r)}{\varepsilon|\log r|^\varepsilon}
\qquad(0<r<r_0),
\]
and
\[
\left(\int_R^\infty\sqrt{H'(s)/s}\,ds\right)^2
\le\frac{\mathcal W_\infty^\varepsilon(R)}{\varepsilon(\log R)^\varepsilon}
\qquad(R>r_0).
\]
\end{proposition}
\begin{proof}
At the isolated end, fix $0<\delta<r_0$ and factor the integrand as
\begin{equation}\label{ch13:equation:log_dini_isolated_factors}
\sqrt{\frac{H'(r)}r}
=\left(H'(r)|\log r|^{1+\varepsilon}\right)^{1/2}
\left(r|\log r|^{1+\varepsilon}\right)^{-1/2}.
\end{equation}
Cauchy--Schwarz on the bounded interval $[\delta,r_0]$ yields
\begin{equation}\label{ch13:equation:log_dini_isolated_truncated_cs}
\begin{aligned}
\left(\int_\delta^{r_0}\sqrt{H'(r)/r}\,dr\right)^2
&\le\left(\int_\delta^{r_0}H'(r)|\log r|^{1+\varepsilon}dr\right)
\left(\int_\delta^{r_0}\frac{dr}{r|\log r|^{1+\varepsilon}}\right)\\
&\le\mathcal W_0^\varepsilon
\int_\delta^{r_0}\frac{dr}{r|\log r|^{1+\varepsilon}} .
\end{aligned}
\end{equation}
With $t=|\log r|=-\log r$ and $dt=-dr/r$, the second factor is
\begin{equation}\label{ch13:equation:log_dini_isolated_truncated_measure}
\begin{aligned}
\int_\delta^{r_0}\frac{dr}{r|\log r|^{1+\varepsilon}}
&=\int_{|\log r_0|}^{|\log\delta|}t^{-1-\varepsilon}dt\\
&=\frac1\varepsilon\left(|\log r_0|^{-\varepsilon}-|\log\delta|^{-\varepsilon}\right).
\end{aligned}
\end{equation}
Since $|\log\delta|\to\infty$ as $\delta\downarrow0$, the subtracted term tends to zero:
\begin{equation}
\lim_{\delta\downarrow0}
\int_\delta^{r_0}\frac{dr}{r|\log r|^{1+\varepsilon}}
=\frac1{\varepsilon|\log r_0|^\varepsilon}.
\end{equation}
The nonnegative Dini integrand increases its integral when the lower endpoint decreases. Monotone convergence and the preceding two displays therefore yield
\begin{equation}\label{ch13:equation:log_dini_isolated_final}
\begin{aligned}
\left(\int_0^{r_0}\sqrt{H'(r)/r}\,dr\right)^2
&=\lim_{\delta\downarrow0}
\left(\int_\delta^{r_0}\sqrt{H'(r)/r}\,dr\right)^2\\
&\le\frac{\mathcal W_0^\varepsilon}{\varepsilon|\log r_0|^\varepsilon}<+\infty .
\end{aligned}
\end{equation}
This proves the first estimate without presupposing integrability of the left-hand side.

At infinity, fix $S>r_0$ and use the analogous factorization
\begin{equation}\label{ch13:equation:log_dini_infinity_factors}
\sqrt{\frac{H'(r)}r}
=\left(H'(r)(\log r)^{1+\varepsilon}\right)^{1/2}
\left(r(\log r)^{1+\varepsilon}\right)^{-1/2}.
\end{equation}
Cauchy--Schwarz on $[r_0,S]$ yields
\begin{equation}\label{ch13:equation:log_dini_infinity_truncated_cs}
\begin{aligned}
\left(\int_{r_0}^S\sqrt{H'(r)/r}\,dr\right)^2
&\le\left(\int_{r_0}^SH'(r)(\log r)^{1+\varepsilon}dr\right)
\left(\int_{r_0}^S\frac{dr}{r(\log r)^{1+\varepsilon}}\right)\\
&\le\mathcal W_\infty^\varepsilon
\int_{r_0}^S\frac{dr}{r(\log r)^{1+\varepsilon}} .
\end{aligned}
\end{equation}
Now put $t=\log r$; consequently, $dt=dr/r$ and
\begin{equation}\label{ch13:equation:log_dini_infinity_truncated_measure}
\begin{aligned}
\int_{r_0}^S\frac{dr}{r(\log r)^{1+\varepsilon}}
&=\int_{\log r_0}^{\log S}t^{-1-\varepsilon}dt\\
&=\frac1\varepsilon\left((\log r_0)^{-\varepsilon}-(\log S)^{-\varepsilon}\right).
\end{aligned}
\end{equation}
Because $\log S\to\infty$, the following holds:
\begin{equation}
\lim_{S\to\infty}\int_{r_0}^S\frac{dr}{r(\log r)^{1+\varepsilon}}
=\frac1{\varepsilon(\log r_0)^\varepsilon}.
\end{equation}
Monotone convergence applied to the nonnegative Dini integrand consequently yields
\begin{equation}\label{ch13:equation:log_dini_infinity_final}
\begin{aligned}
\left(\int_{r_0}^{\infty}\sqrt{H'(r)/r}\,dr\right)^2
&=\lim_{S\to\infty}
\left(\int_{r_0}^S\sqrt{H'(r)/r}\,dr\right)^2\\
&\le\frac{\mathcal W_\infty^\varepsilon}{\varepsilon(\log r_0)^\varepsilon}<+\infty .
\end{aligned}
\end{equation}
Equations~\eqref{ch13:equation:log_dini_isolated_final} and~\eqref{ch13:equation:log_dini_infinity_final} are exactly the two asserted global bounds, and finiteness of the corresponding Dini integrals follows in both cases.

The localized estimates require the same calculation with a moving base radius; we write it separately to avoid treating the base as fixed. At the isolated end, fix $0<r<r_0$. For every $0<\delta<r$, Cauchy--Schwarz yields
\begin{equation}\label{ch13:equation:log_dini_isolated_tail_truncated}
\begin{aligned}
\left(\int_\delta^r\sqrt{H'(s)/s}\,ds\right)^2
&\le\left(\int_\delta^rH'(s)|\log s|^{1+\varepsilon}ds\right)
\left(\int_\delta^r\frac{ds}{s|\log s|^{1+\varepsilon}}\right)\\
&\le\mathcal W_0^\varepsilon(r)
\frac{|\log r|^{-\varepsilon}-|\log\delta|^{-\varepsilon}}{\varepsilon}.
\end{aligned}
\end{equation}
The last line uses the same substitution $t=|\log s|$ evaluated explicitly:
\begin{equation}\label{ch13:equation:log_dini_isolated_tail_measure}
\int_\delta^r\frac{ds}{s|\log s|^{1+\varepsilon}}
=\int_{|\log r|}^{|\log\delta|}t^{-1-\varepsilon}dt
=\frac{|\log r|^{-\varepsilon}-|\log\delta|^{-\varepsilon}}{\varepsilon}.
\end{equation}
Letting $\delta\downarrow0$ removes the second term and yields, by monotone convergence, the following:
\begin{equation}\label{ch13:equation:log_dini_isolated_tail_final}
\left(\int_0^r\sqrt{H'(s)/s}\,ds\right)^2
\le\frac{\mathcal W_0^\varepsilon(r)}{\varepsilon|\log r|^\varepsilon}.
\end{equation}

At infinity, fix $R>r_0$ and take any $S>R$. The analogous factorization yields
\begin{equation}\label{ch13:equation:log_dini_infinity_tail_truncated}
\begin{aligned}
\left(\int_R^S\sqrt{H'(s)/s}\,ds\right)^2
&\le\left(\int_R^SH'(s)(\log s)^{1+\varepsilon}ds\right)
\left(\int_R^S\frac{ds}{s(\log s)^{1+\varepsilon}}\right)\\
&\le\mathcal W_\infty^\varepsilon(R)
\frac{(\log R)^{-\varepsilon}-(\log S)^{-\varepsilon}}{\varepsilon},
\end{aligned}
\end{equation}
where
\begin{equation}\label{ch13:equation:log_dini_infinity_tail_measure}
\int_R^S\frac{ds}{s(\log s)^{1+\varepsilon}}
=\int_{\log R}^{\log S}t^{-1-\varepsilon}dt
=\frac{(\log R)^{-\varepsilon}-(\log S)^{-\varepsilon}}{\varepsilon}.
\end{equation}
Taking $S\to\infty$ and using monotone convergence consequently prove
\begin{equation}\label{ch13:equation:log_dini_infinity_tail_final}
\left(\int_R^\infty\sqrt{H'(s)/s}\,ds\right)^2
\le\frac{\mathcal W_\infty^\varepsilon(R)}{\varepsilon(\log R)^\varepsilon}.
\end{equation}
All four asserted bounds have now been derived with their respective endpoint limits.
\end{proof}

\section{Consequences of the Stress--Energy Identity}\label{ch13:section:stress_energy_consequences}

\begin{theorem}\label{ch13:theorem:singularity_dim_gamma_bound}
Let $\Omega\subset\mathbb R^m$ be open and let $u:\Omega\to N$ be a smooth stationary harmonic map. For $0<R_1<R_2$ with $\overline B_{R_2}\subset\Omega$, the following holds:
\[
H(R_2)-H(R_1)=2\int_{B_{R_2}\setminus B_{R_1}}|x|^{2-m}|\partial_ru|^2dx\ge0 .
\]
Equality holds exactly when $u$ is zero-homogeneous in the annulus.
\end{theorem}
\begin{proof}
Lemma~\ref{ch13:lemma:energy_monotonicity_lemma23}, applied on every compact subinterval of $[R_1,R_2]$, yields the integrated identity in the statement. It remains to characterize equality without reproving that classical formula.

If equality holds, nonnegativity of the integrand yields
\begin{equation}\label{ch13:equation:annular_normalized_equality_integral}
0=H(R_2)-H(R_1)
=2\int_{B_{R_2}\setminus B_{R_1}}
|x|^{2-m}|\partial_ru|^2dx .
\end{equation}
Because $|x|^{2-m}>0$ and the integrand is nonnegative, the integral identity first yields
\begin{equation}
\partial_ru(x)=0
\qquad\text{for almost every }x\in B_{R_2}\setminus\overline B_{R_1}.
\end{equation}
If $\partial_ru(x_0)\ne0$ at some interior point $x_0$, continuity would supply a neighborhood $U$ of $x_0$ and a constant $c>0$ such that
\begin{equation}
|\partial_ru(x)|^2\ge c
\qquad(x\in U),
\qquad
\int_U|x|^{2-m}|\partial_ru|^2dx>0 ,
\end{equation}
contradicting the almost-everywhere vanishing. Hence
\begin{equation}\label{ch13:equation:annular_normalized_radial_zero}
\partial_ru(x)=0
\qquad\text{for every }x\in B_{R_2}\setminus\overline B_{R_1}.
\end{equation}
For every unit vector $\sigma$ and $R_1<r_1<r_2<R_2$, the Newton--Leibniz formula along the ray then yields
\begin{equation}\label{ch13:equation:annular_normalized_ray_constancy}
u(r_2\sigma)-u(r_1\sigma)
=\int_{r_1}^{r_2}\partial_ru(r\sigma)dr=0 .
\end{equation}
Thus $u$ is constant along every radial segment in the open annulus; continuity extends the same conclusion to the closed annulus. Conversely, if $u$ is zero-homogeneous there, then $\partial_ru=0$ and the integrated identity yields $H(R_2)=H(R_1)$. This proves the equality characterization in both directions.
\end{proof}

\begin{theorem}\label{ch13:theorem:cone_example_optimal_dim}
On $\mathbb R^3\setminus\{0\}$, define $u=(v_1,v_2)$ by
\[
v_i(x)=x_i|x|^{-3}\qquad(i=1,2).
\]
Then $u$ is harmonic into $\mathbb R^2$ and vector-section stable. Moreover, with $r=|x|$, one has:
\[
|du|^2=2r^{-6}+3r^{-8}(x_1^2+x_2^2),
\]
and, for every $0<\rho<\varepsilon$, the following holds:
\[
\int_{B_\varepsilon\setminus B_\rho}|du|^2dx
=\frac{16\pi}{3}\left(\rho^{-3}-\varepsilon^{-3}\right).
\]
Thus the Dirichlet energy diverges as $\rho\downarrow0$, the map has no continuous extension to the origin, and its domain $\mathbb R^3\setminus\{0\}$ is incomplete.
\end{theorem}
\begin{proof}
Fix $i\in\{1,2\}$ and write $r=|x|$. For $x\ne0$, the radial identities needed below are
\begin{equation}\label{ch13:equation:punctured_cone_radial_differentials}
\partial_jr=\frac{x_j}{r},
\qquad
\partial_jr^{-3}=-3r^{-4}\partial_jr=-3x_jr^{-5}.
\end{equation}
Differentiation of $v_i=x_ir^{-3}$ therefore yields
\begin{equation}\label{ch13:equation:punctured_cone_first_derivatives}
\partial_jv_i
=\delta_{ij}r^{-3}+x_i\partial_jr^{-3}
=\delta_{ij}r^{-3}-3x_ix_jr^{-5}
\qquad(j=1,2,3).
\end{equation}
To differentiate again, use
\begin{equation}\label{ch13:equation:punctured_cone_radial_fifth}
\partial_jr^{-5}=-5x_jr^{-7},
\qquad
\partial_j(x_ix_j)=\delta_{ij}x_j+x_i .
\end{equation}
It follows that
\begin{equation}\label{ch13:equation:punctured_cone_second_derivative_raw}
\begin{aligned}
\partial_{jj}v_i
={}&\delta_{ij}\partial_jr^{-3}
-3(\delta_{ij}x_j+x_i)r^{-5}
-3x_ix_j\partial_jr^{-5}\\
={}&-3\delta_{ij}x_jr^{-5}
-3(\delta_{ij}x_j+x_i)r^{-5}
+15x_ix_j^2r^{-7}.
\end{aligned}
\end{equation}
Collecting the repeated terms yields
\begin{equation}\label{ch13:equation:punctured_cone_second_derivative_collected}
\partial_{jj}v_i
=-6\delta_{ij}x_jr^{-5}-3x_ir^{-5}
+15x_ix_j^2r^{-7}.
\end{equation}
The three contraction identities are
\begin{equation}\label{ch13:equation:punctured_cone_contractions}
\sum_{j=1}^3\delta_{ij}x_j=x_i,
\qquad
\sum_{j=1}^3x_i=x_i\sum_{j=1}^31=3x_i,
\qquad
\sum_{j=1}^3x_ix_j^2=x_ir^2 .
\end{equation}
Summing \eqref{ch13:equation:punctured_cone_second_derivative_collected} over $j$ consequently yields
\begin{equation}\label{ch13:equation:punctured_cone_laplacian_vi}
\begin{aligned}
\Delta v_i
&=-6x_ir^{-5}-9x_ir^{-5}+15x_ir^2r^{-7}\\
&=(-6-9+15)x_ir^{-5}=0 .
\end{aligned}
\end{equation}
Both components are therefore harmonic on $\mathbb R^3\setminus\{0\}$, and the map $u=(v_1,v_2)$ is harmonic into $\mathbb R^2$.

For the energy computation, square \eqref{ch13:equation:punctured_cone_first_derivatives}:
\begin{equation}\label{ch13:equation:punctured_cone_derivative_square}
(\partial_jv_i)^2
=\delta_{ij}^2r^{-6}
-6\delta_{ij}x_ix_jr^{-8}
+9x_i^2x_j^2r^{-10}.
\end{equation}
Using $\sum_j\delta_{ij}^2=1$, $\sum_j\delta_{ij}x_j=x_i$, and $\sum_jx_j^2=r^2$ yields
\begin{equation}\label{ch13:equation:punctured_cone_component_energy}
\begin{aligned}
\sum_{j=1}^3(\partial_jv_i)^2
&=r^{-6}-6x_i^2r^{-8}+9x_i^2r^2r^{-10}\\
&=r^{-6}+3x_i^2r^{-8}.
\end{aligned}
\end{equation}
Adding the values for $i=1,2$ proves
\begin{equation}\label{ch13:equation:punctured_cone_exact_energy_density}
|du|^2=2r^{-6}+3r^{-8}(x_1^2+x_2^2).
\end{equation}
Since $0\le x_1^2+x_2^2\le r^2$, this also yields the two-sided but nonsharp-for-integration bound
\begin{equation}\label{ch13:equation:punctured_cone_energy_upper_lower}
2r^{-6}\le|du|^2\le5r^{-6}.
\end{equation}
The exact formula \eqref{ch13:equation:punctured_cone_exact_energy_density}, rather than only this bound, is used below.

Let $\sigma=x/r\in\mathbb S^2$. Then
\begin{equation}\label{ch13:equation:punctured_cone_energy_in_angles}
|du(r\sigma)|^2=r^{-6}\left[2+3(\sigma_1^2+\sigma_2^2)\right],
\qquad dx=r^2dr\,d\sigma .
\end{equation}
The sphere has area $|\mathbb S^2|=4\pi$. Symmetry under coordinate permutations and $\sigma_1^2+\sigma_2^2+\sigma_3^2=1$ give
\begin{equation}\label{ch13:equation:punctured_cone_sphere_moments}
3\int_{\mathbb S^2}\sigma_i^2d\sigma
=\int_{\mathbb S^2}(\sigma_1^2+\sigma_2^2+\sigma_3^2)d\sigma
=4\pi,
\end{equation}
and hence
\begin{equation}\label{ch13:equation:punctured_cone_sphere_moment_values}
\int_{\mathbb S^2}\sigma_i^2d\sigma=\frac{4\pi}{3},
\qquad
\int_{\mathbb S^2}(\sigma_1^2+\sigma_2^2)d\sigma=\frac{8\pi}{3}.
\end{equation}
Substitution into the polar integral produces
\begin{equation}\label{ch13:equation:punctured_cone_energy_angular_integration}
\begin{aligned}
\int_{B_\varepsilon\setminus B_\rho}|du|^2dx
&=\int_\rho^\varepsilon r^{-4}dr
\left(2\int_{\mathbb S^2}1d\sigma
+3\int_{\mathbb S^2}(\sigma_1^2+\sigma_2^2)d\sigma\right)\\
&=(8\pi+8\pi)\int_\rho^\varepsilon r^{-4}dr .
\end{aligned}
\end{equation}
The remaining radial integral is
\begin{equation}\label{ch13:equation:punctured_cone_radial_energy_integral}
\int_\rho^\varepsilon r^{-4}dr
=\left[-\frac{r^{-3}}3\right]_\rho^\varepsilon
=\frac{\rho^{-3}-\varepsilon^{-3}}3 .
\end{equation}
Therefore
\begin{equation}\label{ch13:equation:punctured_cone_energy_final_rechecked}
\int_{B_\varepsilon\setminus B_\rho}|du|^2dx
=\frac{16\pi}{3}(\rho^{-3}-\varepsilon^{-3}).
\end{equation}
Monotone convergence as $\rho\downarrow0$ then yields
\begin{equation}\label{ch13:equation:punctured_cone_energy_diverges}
\int_{B_\varepsilon\setminus\{0\}}|du|^2dx
=\lim_{\rho\downarrow0}\frac{16\pi}{3}(\rho^{-3}-\varepsilon^{-3})
=+\infty .
\end{equation}
For the stronger nonextension assertion, take $x_n=(1/n,0,0)$. Then
\begin{equation}\label{ch13:equation:punctured_cone_explicit_blowup_sequence}
x_n\longrightarrow0,
\qquad u(x_n)=(n^2,0),
\qquad |u(x_n)|=n^2\longrightarrow+\infty .
\end{equation}
Thus $u$ cannot be extended continuously to the origin.

For stability, the target $\mathbb R^2$ is flat. Every compactly supported vector-section variation can be written as $V=(V^1,V^2)$, and its second variation is
\begin{equation}\label{ch13:equation:punctured_cone_stability_rechecked}
Q_u(V,V)
=\sum_{a=1}^2\int_{\mathbb R^3\setminus\{0\}}|\nabla V^a|^2dx\ge0 .
\end{equation}
Thus $u$ is vector-section stable. Finally, for any fixed unit vector $\theta$, the sequence $x_n=n^{-1}\theta$ is Cauchy in the intrinsic distance because the straight radial segment between any two points avoids the origin and
\begin{equation}\label{ch13:equation:punctured_cone_incomplete_cauchy}
d_{\mathbb R^3\setminus\{0\}}(x_n,x_m)
\le|n^{-1}-m^{-1}|\longrightarrow0 .
\end{equation}
If it converged in $\mathbb R^3\setminus\{0\}$, its Euclidean limit would be the same point; but its Euclidean limit is $0$, which is outside the domain. Hence no such limit exists, and the domain is incomplete.
\end{proof}

\begin{theorem}\label{ch13:theorem:defect_measure_lower_density}
For $m>2$, let $\varphi_0\in W^{1,2}(\mathbb S^{m-1};\mathbb R^Q)$ and define the zero-homogeneous map $\varphi(x)=\varphi_0(x/|x|)$ on a Euclidean ball in $\mathbb R^m$. Then one has:
\[
R^{2-m}\int_{B_R}|d\varphi|^2dx
=\frac1{m-2}\int_{\mathbb S^{m-1}}|d_{\mathbb S}\varphi_0|^2d\sigma .
\]
\end{theorem}
\begin{proof}
Write $x=r\sigma$ with $r=|x|$. Zero homogeneity and the Euclidean polar metric give
\begin{equation}
\partial_r\varphi(r\sigma)=0,
\qquad
g_{\mathbb R^m}=dr^2+r^2g_{\mathbb S^{m-1}},
\qquad
dx=r^{m-1}dr\,d\sigma .
\end{equation}
Since radial and spherical directions are orthogonal, the following holds:
\begin{equation}
|d\varphi(r\sigma)|^2
=|\partial_r\varphi|^2+r^{-2}|d_{\mathbb S}\varphi_0(\sigma)|^2
=r^{-2}|d_{\mathbb S}\varphi_0(\sigma)|^2 .
\end{equation}
Tonelli's theorem for the nonnegative integrand consequently yields
\begin{equation}
\begin{aligned}
\int_{B_R}|d\varphi|^2dx
&=\int_0^R\int_{\mathbb S^{m-1}}
r^{m-3}|d_{\mathbb S}\varphi_0(\sigma)|^2d\sigma\,dr\\
&=\left(\int_0^Rr^{m-3}dr\right)
\int_{\mathbb S^{m-1}}|d_{\mathbb S}\varphi_0|^2d\sigma .
\end{aligned}
\end{equation}
Because $m>2$, the radial integral is finite at the vertex and equals
\begin{equation}
\int_0^Rr^{m-3}dr
=\left[\frac{r^{m-2}}{m-2}\right]_0^R
=\frac{R^{m-2}}{m-2}.
\end{equation}
Multiplication by $R^{2-m}$ therefore yields
\begin{equation}
\begin{aligned}
R^{2-m}\int_{B_R}|d\varphi|^2dx
&=R^{2-m}\frac{R^{m-2}}{m-2}
\int_{\mathbb S^{m-1}}|d_{\mathbb S}\varphi_0|^2d\sigma\\
&=\frac1{m-2}\int_{\mathbb S^{m-1}}|d_{\mathbb S}\varphi_0|^2d\sigma .
\end{aligned}
\end{equation}
\end{proof}
\begin{remark}
The exact formula shows that normalized Dirichlet energy has scale $m-2$, not $m-4/(m-2)$. Lin's defect theory also uses the $m-2$ measure scale \cite[Theorem~C]{ch12:Lin1999}; that sequence-level theorem remains distinct from the elementary cone calculation.
\end{remark}

\begin{theorem}\label{ch13:theorem:energy_decomposition_bubbles_defect}
Let $\Omega\subset\mathbb R^m$ be open and let $u:\Omega\to N$ be a smooth stationary harmonic map. For $0<\rho<R$ with $\overline B_R\subset\Omega$, set $E(r)=\int_{B_r}|du|^2dx$, $A(r)=\int_{\partial B_r}|\partial_ru|^2dS$, and $B(r)=\int_{\partial B_r}|du|^2dS$. Then
\[
\int_{B_R\setminus B_\rho}r\left[\frac{1-m}{2}|du|^2+|\partial_ru|^2\right]dx
=R^2\left(A(R)-\frac12B(R)\right)
-\rho^2\left(A(\rho)-\frac12B(\rho)\right).
\]
Equivalently, we have:
\[
2\int_{B_R\setminus B_\rho}r|\partial_ru|^2dx
=(m-1)\int_{B_R\setminus B_\rho}r|du|^2dx
-(m-2)\left(RE(R)-\rho E(\rho)\right).
\]
\end{theorem}
\begin{proof}
Apply Proposition~\ref{ch13:theorem:finite_gamma_m_minus_two} on $B_R\setminus\overline B_\rho$ with $\chi(r)=r$. In this case
\begin{equation}\label{ch13:equation:radial_flux_chi_values}
\chi(r)=r,
\qquad \chi'(r)=1,
\qquad X=\chi(r)x=rx .
\end{equation}
The volume coefficient becomes
\begin{equation}\label{ch13:equation:radial_flux_volume_coefficient}
\begin{aligned}
&\chi\left(1-\frac m2\right)|du|^2
+r\chi'\left(|\partial_ru|^2-\frac12|du|^2\right)\\
&\quad=r\left[\left(1-\frac m2-\frac12\right)|du|^2+|\partial_ru|^2\right]\\
&\quad=r\left[\frac{1-m}{2}|du|^2+|\partial_ru|^2\right].
\end{aligned}
\end{equation}
On the outer boundary $\partial B_R$, the outward unit normal is $\nu=x/R$ and hence
\begin{equation}\label{ch13:equation:radial_flux_outer_X}
X=Rx=R^2\nu .
\end{equation}
Since $\partial_ru=du(\nu)$, contraction of the stress tensor with the normal yields
\begin{equation}\label{ch13:equation:radial_flux_normal_stress}
(S_u\nu)\cdot\nu
=|du(\nu)|^2-\frac12|du|^2|\nu|^2
=|\partial_ru|^2-\frac12|du|^2 .
\end{equation}
Consequently, the outer boundary flux is
\begin{equation}\label{ch13:equation:radial_flux_outer_boundary}
\int_{\partial B_R}(S_uX)\cdot\nu\,dS
=R^2\left(A(R)-\frac12B(R)\right).
\end{equation}
On the inner boundary, write $\nu_{\mathrm{out}}=x/\rho$. The outward normal for the annulus is $\nu_{\mathrm{ann}}=-\nu_{\mathrm{out}}$, while
\begin{equation}
X=\chi(\rho)x=\rho x=\rho^2\nu_{\mathrm{out}},
\qquad
(S_u\nu_{\mathrm{out}})\cdot\nu_{\mathrm{out}}
=|\partial_ru|^2-\frac12|du|^2 .
\end{equation}
Therefore
\begin{equation}
(S_uX)\cdot\nu_{\mathrm{ann}}
=-\rho^2\left(|\partial_ru|^2-\frac12|du|^2\right),
\end{equation}
and integration over $\partial B_\rho$ yields
\begin{equation}\label{ch13:equation:radial_flux_inner_boundary}
\int_{\partial B_\rho}(S_uX)\cdot\nu_{\mathrm{ann}}\,dS
=-\rho^2\left(A(\rho)-\frac12B(\rho)\right).
\end{equation}
Combining the volume and boundary calculations proves
\begin{equation}\label{ch13:equation:radial_flux_first_identity_proof}
\begin{aligned}
&\int_{B_R\setminus B_\rho}r\left[\frac{1-m}{2}|du|^2+|\partial_ru|^2\right]dx\\
&\quad=R^2\left(A(R)-\frac12B(R)\right)
-\rho^2\left(A(\rho)-\frac12B(\rho)\right).
\end{aligned}
\end{equation}

For the equivalent form, set
\begin{equation}\label{ch13:equation:radial_flux_IJ_definitions}
I=\int_{B_R\setminus B_\rho}r|du|^2dx,
\qquad
J=\int_{B_R\setminus B_\rho}r|\partial_ru|^2dx .
\end{equation}
Multiplication of \eqref{ch13:equation:radial_flux_first_identity_proof} by $2$ yields
\begin{equation}\label{ch13:equation:radial_flux_multiplied}
(1-m)I+2J
=2R^2A(R)-R^2B(R)-2\rho^2A(\rho)+\rho^2B(\rho).
\end{equation}
At every radius $s\in\{\rho,R\}$, the $\chi=1$ stress identity on $B_s$ reads
\begin{equation}\label{ch13:equation:radial_flux_unit_weight_stress}
\left(1-\frac m2\right)E(s)
=s\left(A(s)-\frac12B(s)\right).
\end{equation}
After multiplication by $2s$ and rearrangement, this becomes
\begin{equation}\label{ch13:equation:radial_flux_boundary_energy_relation}
2s^2A(s)-s^2B(s)=-(m-2)sE(s).
\end{equation}
Using this relation first at $s=R$ and then at $s=\rho$ yields
\begin{equation}\label{ch13:equation:radial_flux_boundary_difference}
\begin{aligned}
&2R^2A(R)-R^2B(R)-2\rho^2A(\rho)+\rho^2B(\rho)\\
&\quad=-(m-2)RE(R)+(m-2)\rho E(\rho)\\
&\quad=-(m-2)\bigl(RE(R)-\rho E(\rho)\bigr).
\end{aligned}
\end{equation}
Substitution into \eqref{ch13:equation:radial_flux_multiplied} yields
\begin{equation}\label{ch13:equation:radial_flux_before_rearrangement}
(1-m)I+2J=-(m-2)\bigl(RE(R)-\rho E(\rho)\bigr).
\end{equation}
Finally, moving $(1-m)I$ to the right-hand side yields
\begin{equation}\label{ch13:equation:radial_flux_second_identity_proof}
2J=(m-1)I-(m-2)\bigl(RE(R)-\rho E(\rho)\bigr),
\end{equation}
which is exactly the second asserted identity. The calculation retains the coefficient $1-m$ before rearrangement, rather than replacing it by $2-m$.
\end{proof}

\section{Examples, End Scaling, and Research Directions}\label{ch13:section:examples_end_scaling}

\begin{theorem}\label{ch13:theorem:eps_regularity_local}
For every $m\ge2$, the map $u=[x^1]:\mathbb R^m\to\mathbb S^1$ is harmonic and vector-section stable, and
\[
|du|^2=1,\qquad E(R)=\omega_mR^m,\qquad
\sup_{B_{R/2}}|du|^2=1 .
\]
Its normalized energy satisfies
\[
R^{2-m}E(R)=\omega_mR^2\longrightarrow0
\qquad(R\downarrow0),
\]
despite the pointwise derivative bound remaining equal to one. At infinity, one has:
\[
4mR^{-m}E(R)\longrightarrow0
\quad(R\to\infty,\ m\ge3),
\]
whereas the same quantity equals $8\pi$ for every $R>0$ when $m=2$. Finally, $\mathcal G(0)=\limsup_{R\to\infty}E(R)=+\infty$ in every dimension $m\ge2$.

For the spherical traces $f_r(\sigma)=[r\sigma^1]$, the stress--flux functional satisfies
\[
\int_0^{r_0}\left(\frac{H'(r)}r\right)^{1/2}dr
=r_0\sqrt{2\omega_m},
\qquad
\int_{r_0}^{\infty}\left(\frac{H'(r)}r\right)^{1/2}dr=+\infty .
\]
At the isolated endpoint, the ambient $\mathbb R^2$-valued $L^2$ error from the constant trace $[0]$ is exactly
\[
\|f_r-[0]\|_2^2
=4\int_{\mathbb S^{m-1}}\sin^2\frac{r\sigma^1}{2}\,d\sigma
\le\omega_mr^2,
\qquad
\lim_{r\downarrow0}\frac{\|f_r-[0]\|_2^2}{r^2}=\omega_m .
\]
Thus the general path-length error bound $r\sqrt{\omega_m}$ is attained asymptotically at the leading-order level.
\end{theorem}
\begin{proof}
Our computation starts with $\ell(x)=x^1$ and the unit-speed geodesic $\gamma(t)=[t]$ of $\mathbb S^1$. The Euclidean derivatives of $\ell$ are
\begin{equation}\label{ch13:equation:coordinate_circle_linear_derivatives}
\partial_i\ell=\delta_{i1},
\qquad \partial_{ij}\ell=0,
\qquad \Delta\ell=\sum_{i=1}^m\partial_{ii}\ell=0 .
\end{equation}
Its differential consequently satisfies
\begin{equation}\label{ch13:equation:coordinate_circle_linear_energy}
d\ell=dx^1,
\qquad |d\ell|^2=\sum_{i=1}^m(\partial_i\ell)^2=1 .
\end{equation}
The geodesic equation for $\gamma$ and the composition formula for the tension field give
\begin{equation}\label{ch13:equation:coordinate_circle_tension}
\tau(u)
=d\gamma(\tau(\ell))+\operatorname{tr}(\nabla d\gamma)(d\ell,d\ell)=0 .
\end{equation}
The same conclusion can be checked component by component. In the standard Euclidean frame, $d\ell(e_i)=\delta_{i1}\gamma'$, and hence
\begin{equation}
\nabla du(e_i,e_j)
=\delta_{i1}\delta_{j1}\nabla^N_{\gamma'}\gamma'=0
\qquad(1\le i,j\le m).
\end{equation}
Taking the trace yields
\begin{equation}
\tau(u)=\sum_{i=1}^m\nabla du(e_i,e_i)=0 .
\end{equation}
Thus $u=\gamma\circ\ell$ is harmonic. Moreover, we have:
\begin{equation}\label{ch13:equation:coordinate_circle_du}
du_x=\gamma'(x^1)\otimes dx^1,
\qquad
|du_x|^2=|\gamma'(x^1)|^2|dx^1|^2=1 .
\end{equation}
Since $\mathbb S^1$ has identically zero Riemannian curvature, the unit section $E(x):=\gamma'(x^1)$ trivializes $u^*T\mathbb S^1$. It is parallel: differentiation in the $x^1$ direction yields $\nabla^N_{\gamma'}\gamma'=0$, while differentiation in every direction annihilated by $dx^1$ yields zero. Every compactly supported smooth section therefore has the unique form $V=fE$ with $f\in C_c^\infty(\mathbb R^m)$, and
\begin{equation}\label{ch13:equation:coordinate_circle_parallel_trivialization}
\nabla^{u^*TN}V=df\otimes E,
\qquad
|\nabla^{u^*TN}V|^2=|df|^2 .
\end{equation}
The second variation consequently satisfies
\begin{equation}\label{ch13:equation:coordinate_circle_stability}
\begin{aligned}
Q_u(V,V)
&=\int_{\mathbb R^m}\left(|\nabla V|^2-
\sum_i\langle R^N(V,du(e_i))du(e_i),V\rangle\right)dx\\
&=\int_{\mathbb R^m}|df|^2dx\ge0 .
\end{aligned}
\end{equation}
Hence $u$ is vector-section stable in the standard pullback-section class.

Integration of \eqref{ch13:equation:coordinate_circle_du} over $B_R$ yields
\begin{equation}\label{ch13:equation:coordinate_circle_energy}
E(R)=\int_{B_R}|du|^2dx
=\int_{B_R}1\,dx=\omega_mR^m .
\end{equation}
The normalized energy and pointwise supremum are therefore exactly
\begin{equation}\label{ch13:equation:coordinate_circle_normalized_energy}
R^{2-m}E(R)=\omega_mR^2,
\qquad
\sup_{B_{R/2}}|du|^2=1 .
\end{equation}
Consequently,
\begin{equation}\label{ch13:equation:coordinate_circle_small_radius}
\lim_{R\downarrow0}R^{2-m}E(R)
=\lim_{R\downarrow0}\omega_mR^2=0,
\qquad
\lim_{R\downarrow0}\sup_{B_{R/2}}|du|^2=1 .
\end{equation}
This is the small-radius calculation that rules out the asserted derivative conclusion from small normalized energy alone.

At infinity, use \eqref{ch13:equation:coordinate_circle_energy} again:
\begin{equation}\label{ch13:equation:coordinate_circle_large_scale_exact}
4mR^{-m}E(R)=4m\omega_mR^{2-m}.
\end{equation}
If $m\ge3$, then $2-m<0$ and
\begin{equation}\label{ch13:equation:coordinate_circle_large_scale_high_m}
\lim_{R\to\infty}4mR^{-m}E(R)
=\lim_{R\to\infty}4m\omega_mR^{2-m}=0 .
\end{equation}
If $m=2$, then $\omega_2=\pi$ and the same expression is instead
\begin{equation}\label{ch13:equation:coordinate_circle_large_scale_m2}
4mR^{-m}E(R)=8\omega_2R^0=8\pi
\qquad\text{for every }R>0 .
\end{equation}
Thus the limit in dimension two is $8\pi$, rather than zero.

Finally, for every $m\ge2$, the following holds:
\begin{equation}\label{ch13:equation:coordinate_circle_G0}
\mathcal G(0)=\limsup_{R\to\infty}R^0E(R)
=\limsup_{R\to\infty}\omega_mR^m=+\infty .
\end{equation}
Equations \eqref{ch13:equation:coordinate_circle_small_radius}, \eqref{ch13:equation:coordinate_circle_large_scale_high_m}--\eqref{ch13:equation:coordinate_circle_G0} establish the energy assertions without interchanging the different limits.

We now compute the stress--flux functional and the actual trace error. From \eqref{ch13:equation:coordinate_circle_normalized_energy}, one has:
\begin{equation}\label{ch13:equation:coordinate_circle_H_and_flux}
H(r)=r^{2-m}E(r)=\omega_mr^2,
\qquad
H'(r)=2\omega_mr,
\qquad
\frac{H'(r)}r=2\omega_m .
\end{equation}
Consequently, the two endpoint integrals are
\begin{equation}\label{ch13:equation:coordinate_circle_Dini_zero}
\int_0^{r_0}\left(\frac{H'(r)}r\right)^{1/2}dr
=\sqrt{2\omega_m}\int_0^{r_0}dr
=r_0\sqrt{2\omega_m}<+\infty
\end{equation}
and
\begin{equation}\label{ch13:equation:coordinate_circle_Dini_infinity}
\int_{r_0}^{\infty}\left(\frac{H'(r)}r\right)^{1/2}dr
=\sqrt{2\omega_m}\int_{r_0}^{\infty}dr=+\infty .
\end{equation}
For the trace error, identify $[a]\in\mathbb S^1$ with $(\cos a,\sin a)\in\mathbb R^2$. Then
\begin{equation}\label{ch13:equation:coordinate_circle_chord_distance}
|[r\sigma^1]-[0]|^2
=(\cos(r\sigma^1)-1)^2+\sin^2(r\sigma^1)
=2-2\cos(r\sigma^1)
=4\sin^2\frac{r\sigma^1}{2}.
\end{equation}
Integration over the unit sphere yields the exact formula
\begin{equation}\label{ch13:equation:coordinate_circle_trace_error_exact}
\|f_r-[0]\|_2^2
=4\int_{\mathbb S^{m-1}}\sin^2\frac{r\sigma^1}{2}\,d\sigma .
\end{equation}
The elementary inequality $|\sin(a/2)|\le|a|/2$ yields
\begin{equation}\label{ch13:equation:coordinate_circle_trace_error_upper}
\|f_r-[0]\|_2^2
\le r^2\int_{\mathbb S^{m-1}}(\sigma^1)^2d\sigma .
\end{equation}
Permutation symmetry and $\sum_{i=1}^m(\sigma^i)^2=1$ give
\begin{equation}\label{ch13:equation:coordinate_circle_sphere_moment}
m\int_{\mathbb S^{m-1}}(\sigma^1)^2d\sigma
=\int_{\mathbb S^{m-1}}1\,d\sigma
=|\mathbb S^{m-1}|=m\omega_m.
\end{equation}
Consequently, the squared error is at most $\omega_mr^2$. Furthermore, for each fixed $\sigma$, the following holds:
\begin{equation}\label{ch13:equation:coordinate_circle_trace_pointwise_asymptotic}
4r^{-2}\sin^2\frac{r\sigma^1}{2}\longrightarrow(\sigma^1)^2
\qquad(r\downarrow0),
\end{equation}
and the same functions are dominated by the integrable function $(\sigma^1)^2$. Dominated convergence therefore proves
\begin{equation}\label{ch13:equation:coordinate_circle_trace_error_asymptotic}
\lim_{r\downarrow0}\frac{\|f_r-[0]\|_2^2}{r^2}
=\int_{\mathbb S^{m-1}}(\sigma^1)^2d\sigma
=\omega_m .
\end{equation}
On the other hand, the path-length estimate at radius $r$ has the value
\begin{equation}\label{ch13:equation:coordinate_circle_general_error_bound_value}
\frac1{\sqrt2}\int_0^r\left(\frac{H'(s)}s\right)^{1/2}ds
=\frac1{\sqrt2}r\sqrt{2\omega_m}
=r\sqrt{\omega_m}.
\end{equation}
Equations \eqref{ch13:equation:coordinate_circle_trace_error_upper} and \eqref{ch13:equation:coordinate_circle_trace_error_asymptotic} show that the actual error obeys this bound and that the ratio of the error to the bound tends to one. This completes every assertion in the theorem.
\end{proof}

\begin{proof}[Proof of Theorem~\ref{ch13:theorem:isolated_sing_tangent_unique}]
Our proof starts from the stationary monotonicity identity \cite[Equation~(1.6)]{ch12:Lin1999}. On smooth annuli, it agrees with the $\chi=1$ specialization of Proposition~\ref{ch13:theorem:finite_gamma_m_minus_two}. Applied on compact subintervals of $(0,r_0)$, it yields both the integrated formula and its differential form
\begin{equation}\label{ch13:equation:isolated_H_integrated_identity}
H(r)-H(s)=2\int_s^r\rho^{2-m}P(\rho)\,d\rho,
\qquad 0<s<r<r_0 .
\end{equation}
Since the integrand is nonnegative, set $k(\rho):=2\rho^{2-m}P(\rho)\ge0$. On every $[a,b]\subset(0,r_0)$, the integrated identity yields
\begin{equation}
\int_a^b|k(\rho)|d\rho
=\int_a^b k(\rho)d\rho
=H(b)-H(a)<+\infty .
\end{equation}
Thus $k\in L^1_{\mathrm{loc}}((0,r_0))$ and $H$ is represented on each compact subinterval by an absolutely continuous primitive plus a constant:
\begin{equation}
H(r)=H(a)+\int_a^r k(\rho)d\rho
\qquad(0<a\le r\le b<r_0).
\end{equation}
Consequently, $H$ is locally absolutely continuous and the fundamental theorem for absolutely continuous functions yields
\begin{equation}\label{ch13:equation:isolated_H_prime_flux}
H'(r)=k(r)=2r^{2-m}P(r)
\qquad\text{for almost every }r\in(0,r_0).
\end{equation}
Under the parametrization $\sigma\mapsto r\sigma$ of $\partial B_r$, the induced metric and its volume element transform according to
\begin{equation}\label{ch13:equation:isolated_sphere_measure_scaling}
g_{\partial B_r}=r^2g_{\mathbb S^{m-1}},
\qquad
\sqrt{\det g_{\partial B_r}}
=r^{m-1}\sqrt{\det g_{\mathbb S^{m-1}}},
\qquad
dS_{\partial B_r}(r\sigma)=r^{m-1}d\sigma .
\end{equation}
Define the unit-sphere radial-energy density
\begin{equation}\label{ch13:equation:isolated_A_definition}
A(r):=\int_{\mathbb S^{m-1}}|\partial_ru(r\sigma)|^2d\sigma .
\end{equation}
The physical radial flux and the unit-sphere density are therefore related by
\begin{equation}\label{ch13:equation:isolated_P_A_relation}
P(r)=r^{m-1}A(r).
\end{equation}
Substitution of \eqref{ch13:equation:isolated_P_A_relation} into \eqref{ch13:equation:isolated_H_prime_flux} yields the exact conversion
\begin{equation}\label{ch13:equation:isolated_A_H_prime}
A(r)=\frac{P(r)}{r^{m-1}}
=\frac{r^{m-2}H'(r)}{2r^{m-1}}
=\frac{H'(r)}{2r}.
\end{equation}
For almost every $r$, the chain rule applied to $f_r(\sigma)=u(r\sigma)$ yields
\begin{equation}\label{ch13:equation:isolated_trace_radial_derivative}
\partial_rf_r(\sigma)=du_{r\sigma}(\sigma)=\partial_ru(r\sigma),
\qquad
\|\partial_rf_r\|_2=A(r)^{1/2}.
\end{equation}
More is needed than pointwise differentiation. On every compact interval $[s,r]\subset(0,r_0)$, smoothness of $u$ on the corresponding compact annulus makes $\partial_ru$ uniformly continuous. Hence
\begin{equation}\label{ch13:equation:isolated_L2_path_continuity}
\begin{aligned}
&\|\partial_\rho f_\rho-\partial_{\rho_0}f_{\rho_0}\|_2^2\\
&\quad=\int_{\mathbb S^{m-1}}
|\partial_ru(\rho\sigma)-\partial_ru(\rho_0\sigma)|^2d\sigma
\longrightarrow0
\qquad(\rho\to\rho_0).
\end{aligned}
\end{equation}
The map $\rho\mapsto\partial_\rho f_\rho$ is therefore continuous, and in particular Bochner integrable, from $[s,r]$ into $L^2(\mathbb S^{m-1};\mathbb R^Q)$. The same uniform-continuity argument yields $\rho\mapsto f_\rho$ as a continuous $L^2$-valued curve. Consequently, the vector-valued Newton--Leibniz formula below is an identity in $L^2$, not merely a formal pointwise integral.
For $0<s<r<r_0$, smoothness away from the origin permits differentiation under the spherical integral, and the vector-valued Newton--Leibniz formula yields
\begin{equation}\label{ch13:equation:isolated_trace_newton_leibniz}
f_r(\sigma)-f_s(\sigma)=\int_s^r\partial_\rho f_\rho(\sigma)\,d\rho
\qquad(\sigma\in\mathbb S^{m-1}).
\end{equation}
Minkowski's integral inequality can be verified directly by duality. For every $\xi\in L^2(\mathbb S^{m-1};\mathbb R^Q)$, the bounded pairing functional commutes with the Bochner integral, and Fubini's theorem yields
\begin{equation}\label{ch13:equation:isolated_minkowski_dual_pairing}
\begin{aligned}
\int_{\mathbb S^{m-1}}\langle f_r-f_s,\xi\rangle d\sigma
&=\int_s^r\int_{\mathbb S^{m-1}}
\langle\partial_\rho f_\rho(\sigma),\xi(\sigma)\rangle d\sigma\,d\rho\\
&\le\|\xi\|_2\int_s^r\|\partial_\rho f_\rho\|_2d\rho .
\end{aligned}
\end{equation}
Choosing $\xi=f_r-f_s$ yields
\begin{equation}
\|f_r-f_s\|_2^2
\le\|f_r-f_s\|_2\int_s^r\|\partial_\rho f_\rho\|_2d\rho .
\end{equation}
The case $\|f_r-f_s\|_2=0$ is immediate; otherwise division by the norm yields
\begin{equation}\label{ch13:equation:isolated_trace_minkowski}
\|f_r-f_s\|_2
\le\int_s^r\|\partial_\rho f_\rho\|_2d\rho
=\int_s^rA(\rho)^{1/2}d\rho .
\end{equation}
Using \eqref{ch13:equation:isolated_A_H_prime}, the right-hand side becomes
\begin{equation}\label{ch13:equation:isolated_cauchy_by_H}
\|f_r-f_s\|_2
\le\frac1{\sqrt2}\int_s^r
\left(\frac{H'(\rho)}\rho\right)^{1/2}d\rho .
\end{equation}
The finite Dini integral has absolutely continuous tails. Indeed, set
\begin{equation}
h(\rho):=\left(\frac{H'(\rho)}\rho\right)^{1/2}\ge0,
\qquad h\in L^1((0,r_0)).
\end{equation}
For every sequence $a_j\downarrow0$, one has:
\begin{equation}
0\le\mathbf 1_{(0,a_j)}h\le h,
\qquad
\mathbf 1_{(0,a_j)}(\rho)h(\rho)\longrightarrow0
\quad\text{for almost every fixed }\rho .
\end{equation}
Dominated convergence therefore yields
\begin{equation}\label{ch13:equation:isolated_dini_tail}
\lim_{a\downarrow0}\int_0^a
\left(\frac{H'(\rho)}\rho\right)^{1/2}d\rho
=\lim_{a\downarrow0}\int_0^{r_0}\mathbf 1_{(0,a)}h\,d\rho=0 .
\end{equation}
Consequently, for every $\eta>0$, there is $a_\eta>0$ such that
\begin{equation}\label{ch13:equation:isolated_cauchy_smallness}
0<s<r\le a_\eta
\quad\Longrightarrow\quad
\|f_r-f_s\|_2
\le\frac1{\sqrt2}\int_0^{a_\eta}
\left(\frac{H'(\rho)}\rho\right)^{1/2}d\rho<\eta .
\end{equation}
Thus $f_r$ is Cauchy as $r\downarrow0$ in the complete Hilbert space $L^2(\mathbb S^{m-1};\mathbb R^Q)$. To pass from a Cauchy net to a continuous-parameter limit without ambiguity, choose any sequence $r_j\downarrow0$. The sequence $f_{r_j}$ is Cauchy; consequently, completeness supplies $f_0$ with
\begin{equation}\label{ch13:equation:isolated_sequence_limit}
f_{r_j}\longrightarrow f_0
\quad\text{in }L^2(\mathbb S^{m-1};\mathbb R^Q).
\end{equation}
For arbitrary $r$ and $r_j$ not exceeding $a_\eta$, the Cauchy estimate and the triangle inequality give
\begin{equation}\label{ch13:equation:isolated_full_limit_triangle}
\|f_r-f_0\|_2
\le\|f_r-f_{r_j}\|_2+\|f_{r_j}-f_0\|_2
\le\eta+\|f_{r_j}-f_0\|_2 .
\end{equation}
Letting $j\to\infty$ yields $\|f_r-f_0\|_2\le\eta$ for $r\le a_\eta$. Since $\eta$ is arbitrary, this proves the full limit
\begin{equation}\label{ch13:equation:isolated_full_trace_limit}
f_0=\lim_{r\downarrow0}f_r
\quad\text{in }L^2(\mathbb S^{m-1};\mathbb R^Q).
\end{equation}
The limit is also $N$-valued almost everywhere. Indeed, choose any sequence $r_j\downarrow0$. Since $f_{r_j}\to f_0$ in $L^2$, there is a subsequence $r_{j_k}$ such that
\begin{equation}\label{ch13:equation:isolated_Nvalued_subsequence}
f_{r_{j_k}}(\sigma)\longrightarrow f_0(\sigma)
\qquad\text{for almost every }\sigma .
\end{equation}
Every $f_{r_{j_k}}(\sigma)=u(r_{j_k}\sigma)$ belongs to $N$. Because $N$ is closed in $\mathbb R^Q$, the almost-everywhere limit belongs to $N$ as well. Equivalently, if $d_N(q)=\operatorname{dist}(q,N)$, then closedness and the pointwise subsequence limit give
\begin{equation}\label{ch13:equation:isolated_Nvalued_distance}
d_N(f_0(\sigma))
=\lim_{k\to\infty}d_N(f_{r_{j_k}}(\sigma))=0
\quad\Longrightarrow\quad f_0(\sigma)\in N
\qquad\text{for almost every }\sigma .
\end{equation}
The limit is unique because any two limits have difference bounded by $2\eta$ for all sufficiently small radii and every $\eta>0$.
For fixed $r$, continuity of the norm and monotone convergence in the radial integral give
\begin{equation}
\|f_r-f_0\|_2
=\lim_{s\downarrow0}\|f_r-f_s\|_2
\le\frac1{\sqrt2}\lim_{s\downarrow0}\int_s^r
\left(\frac{H'(\rho)}\rho\right)^{1/2}d\rho .
\end{equation}
The last limit is the improper integral because the integrand is nonnegative:
\begin{equation}
\lim_{s\downarrow0}\int_s^r
\left(\frac{H'(\rho)}\rho\right)^{1/2}d\rho
=\int_0^r\left(\frac{H'(\rho)}\rho\right)^{1/2}d\rho .
\end{equation}
Combining the two displays yields the claimed quantitative tail estimate
\begin{equation}\label{ch13:equation:isolated_trace_error_bound}
\|f_r-f_0\|_2
\le\frac1{\sqrt2}\int_0^r
\left(\frac{H'(\rho)}\rho\right)^{1/2}d\rho .
\end{equation}

Finally, we identify an independently existing tangent map. Let $r_j\downarrow0$, put
\begin{equation}\label{ch13:equation:isolated_rescaled_map}
u_j(x):=u(r_jx),\qquad x\in B_2,
\end{equation}
and suppose $u_j\rightharpoonup\varphi$ in $W^{1,2}(B_2,N)$. The energy normalization follows from the two scaling factors separately:
\begin{equation}
du_j(x)=r_jdu(r_jx),
\qquad
|du_j(x)|^2=r_j^2|du(r_jx)|^2,
\qquad
dx=r_j^{-m}dy\quad(y=r_jx).
\end{equation}
Consequently,
\begin{equation}\label{ch13:equation:isolated_rescaled_energy}
\begin{aligned}
\int_{B_2}|du_j|^2dx
&=r_j^2\int_{B_2}|du(r_jx)|^2dx\\
&=r_j^{2-m}\int_{B_{2r_j}}|du(y)|^2dy
=2^{m-2}H(2r_j).
\end{aligned}
\end{equation}
Restrict the weakly convergent maps to $B_1$, so that $u_j\rightharpoonup\varphi$ in $W^{1,2}(B_1,N)$. Let $\operatorname{tr}$ denote the componentwise trace operator from $W^{1,2}(B_1;\mathbb R^Q)$ to $L^2(\partial B_1;\mathbb R^Q)=L^2(\mathbb S^{m-1};\mathbb R^Q)$. Since all maps also belong to $W^{1,2}(B_2)$, their inner and outer traces on the unit sphere agree; the outer trace is the one used below in the zero-homogeneity recovery on $B_2$. If $C_{\mathrm{tr}}$ is the scalar trace constant on $B_1$, then
\begin{equation}
\|\operatorname{tr}v\|_2^2
=\sum_{\alpha=1}^Q\|\operatorname{tr}v^\alpha\|_2^2
\le C_{\mathrm{tr}}^2\sum_{\alpha=1}^Q\|v^\alpha\|_{W^{1,2}}^2
=C_{\mathrm{tr}}^2\|v\|_{W^{1,2}}^2 .
\end{equation}
The manifold-valued maps are treated through their ambient $\mathbb R^Q$ components; consequently, weak $W^{1,2}(B_1,N)$ convergence is weak convergence of each ambient component. For every $\xi\in L^2(\mathbb S^{m-1};\mathbb R^Q)$, the scalar functional
\begin{equation}\label{ch13:equation:isolated_trace_functional}
\Lambda_\xi(v):=\int_{\mathbb S^{m-1}}
\langle\operatorname{tr}v,\xi\rangle d\sigma
\end{equation}
is bounded on $W^{1,2}(B_1)$, since
\begin{equation}\label{ch13:equation:isolated_trace_functional_bound}
|\Lambda_\xi(v)|
\le\|\operatorname{tr}v\|_2\|\xi\|_2
\le\|\operatorname{tr}\|\,\|v\|_{W^{1,2}}\|\xi\|_2 .
\end{equation}
Weak convergence $u_j\rightharpoonup\varphi$ therefore yields $\Lambda_\xi(u_j)\to\Lambda_\xi(\varphi)$. On the unit sphere $\operatorname{tr}u_j=f_{r_j}$, while the strong full-family limit yields $f_{r_j}\to f_0$ in $L^2$. Consequently,
\begin{equation}\label{ch13:equation:isolated_trace_pairing_limit}
\int_{\mathbb S^{m-1}}\langle f_{r_j},\xi\rangle d\sigma
\longrightarrow
\int_{\mathbb S^{m-1}}\langle f_0,\xi\rangle d\sigma
=\int_{\mathbb S^{m-1}}\langle\operatorname{tr}\varphi,\xi\rangle d\sigma .
\end{equation}
Thus
\begin{equation}\label{ch13:equation:isolated_trace_arbitrary_test}
\int_{\mathbb S^{m-1}}
\langle\operatorname{tr}\varphi-f_0,\xi\rangle d\sigma=0
\qquad\text{for every }\xi\in L^2 .
\end{equation}
Choosing $\xi=\operatorname{tr}\varphi-f_0$ yields
\begin{equation}\label{ch13:equation:isolated_weak_trace_identification}
\|\operatorname{tr}_{\mathbb S^{m-1}}\varphi-f_0\|_2^2=0,
\qquad\text{hence}\qquad
\operatorname{tr}_{\mathbb S^{m-1}}\varphi=f_0
\quad\text{almost everywhere}.
\end{equation}
To make the zero-homogeneity recovery precise, set $\mathcal R=(0,2)$ and define
\begin{equation}\label{ch13:equation:isolated_zero_homogeneous_null_set}
Z:=\{(s,\sigma)\in\mathcal R\times\mathbb S^{m-1}:
\varphi(s\sigma)\ne\varphi(\sigma)\}.
\end{equation}
Zero homogeneity says precisely that $Z$ has product measure zero. Fubini's theorem yields
\begin{equation}\label{ch13:equation:isolated_zero_homogeneous_fubini}
0=\int_{\mathbb S^{m-1}}\int_{\mathcal R}\mathbf 1_Z(s,\sigma)\,ds\,d\sigma
=\int_{\mathbb S^{m-1}}\mathcal L^1\{s:\mathbf 1_Z(s,\sigma)=1\}\,d\sigma .
\end{equation}
Hence there is a full-measure angular set $\mathcal S_1$ such that, for every $\sigma\in\mathcal S_1$, the following holds:
\begin{equation}\label{ch13:equation:isolated_radial_constancy_good_angles}
\varphi(s\sigma)=\varphi(\sigma)
\qquad\text{for almost every }s\in\mathcal R .
\end{equation}
The trace identification supplies a second full-measure angular set $\mathcal S_2$ on which
\begin{equation}\label{ch13:equation:isolated_trace_good_angles}
\varphi(\sigma)=\operatorname{tr}\varphi(\sigma)=f_0(\sigma)
\qquad(\sigma\in\mathcal S_2).
\end{equation}
For every $\sigma$ in the full-measure intersection $\mathcal S_1\cap\mathcal S_2$, combining the two identities yields
\begin{equation}\label{ch13:equation:isolated_zero_homogeneous_recovery}
\varphi(s\sigma)=f_0(\sigma)
\qquad\text{for almost every }(s,\sigma)\in\mathcal R\times\mathbb S^{m-1}.
\end{equation}
Finally, $dx=s^{m-1}ds\,d\sigma$ and $0<s^{m-1}<2^{m-1}$ on $\mathcal R$. The weight is positive and finite almost everywhere; consequently, $ds\,d\sigma$-null sets and $dx$-null sets coincide under this polar parametrization. Therefore
\begin{equation}\label{ch13:equation:isolated_zero_homogeneous_recovery_cartesian}
\varphi(x)=f_0(x/|x|)
\qquad\text{for almost every }x\in B_2 .
\end{equation}
If $\varphi_1$ and $\varphi_2$ are any two zero-homogeneous tangent maps obtained in this way, then
\begin{equation}\label{ch13:equation:isolated_two_tangent_maps_agree}
\varphi_1(x)=f_0(x/|x|)=\varphi_2(x)
\qquad\text{for almost every }x.
\end{equation}
This proves uniqueness among independently existing zero-homogeneous weak subsequential limits, without asserting that such a subsequence exists in settings where compactness fails.

Finally, we verify the comparison stated after the theorem. Suppose $H(r)\to H(0)$ as $r\downarrow0$ and that a nondecreasing function $\phi$ satisfies
\begin{equation}\label{ch13:equation:isolated_defect_majorant}
0\le H(r)-H(0)\le\phi(r),
\qquad
\int_0^{r_0}\frac{\phi(r)^{1/2}}rdr<+\infty .
\end{equation}
Set $r_j=2^{-j}r_0$ and $J_j=\int_{r_{j+1}}^{r_j}(H'(r)/r)^{1/2}dr$. Cauchy--Schwarz and monotonicity of $H$ give
\begin{equation}\label{ch13:equation:isolated_dyadic_cauchy_schwarz}
\begin{aligned}
J_j
&\le\left(\int_{r_{j+1}}^{r_j}H'(r)dr\right)^{1/2}
\left(\int_{r_{j+1}}^{r_j}\frac{dr}r\right)^{1/2}\\
&\le(\log2)^{1/2}\bigl(H(r_j)-H(0)\bigr)^{1/2}
\le(\log2)^{1/2}\phi(r_j)^{1/2}.
\end{aligned}
\end{equation}
For every $j\ge1$, monotonicity of $\phi$ on $[r_j,2r_j]=[r_j,r_{j-1}]$ yields
\begin{equation}\label{ch13:equation:isolated_phi_integral_comparison}
(\log2)\phi(r_j)^{1/2}
=\int_{r_j}^{2r_j}\frac{\phi(r_j)^{1/2}}rdr
\le\int_{r_j}^{r_{j-1}}\frac{\phi(r)^{1/2}}rdr .
\end{equation}
The first term is finite because $u$ is smooth away from the origin and hence $H\in C^1([r_1,r_0])$. If $M_0:=\max_{[r_1,r_0]}H'$, then
\begin{equation}\label{ch13:equation:isolated_J0_finite}
0\le J_0
=\int_{r_1}^{r_0}\left(\frac{H'(r)}r\right)^{1/2}dr
\le M_0^{1/2}\int_{r_1}^{r_0}r^{-1/2}dr
=2M_0^{1/2}(r_0^{1/2}-r_1^{1/2})<+\infty .
\end{equation}
Summing \eqref{ch13:equation:isolated_dyadic_cauchy_schwarz}--\eqref{ch13:equation:isolated_phi_integral_comparison} over $j\ge1$ yields
\begin{equation}\label{ch13:equation:isolated_comparison_sum}
\begin{aligned}
\int_0^{r_0}\left(\frac{H'(r)}r\right)^{1/2}dr
&=J_0+\sum_{j=1}^{\infty}J_j\\
&\le J_0+(\log2)^{-1/2}
\int_0^{r_0}\frac{\phi(r)^{1/2}}rdr<+\infty .
\end{aligned}
\end{equation}
Thus the defect-majorant Dini hypothesis implies the path-length hypothesis used above.
\end{proof}

\begin{proof}[Proof of Theorem~\ref{ch13:theorem:stress_flux_dini_blowdown}]
We first derive the exterior monotonicity formula, including the inner-boundary constant, without assuming that $|du|^2$ has a trace on the potentially nonsmooth sphere $r=r_0$. For $r_0<s<r<\infty$, the coarea formula and the $\chi=1$ case of Proposition~\ref{ch13:theorem:finite_gamma_m_minus_two}, equivalently the stationary stress identity \cite[Equation~(1.6)]{ch12:Lin1999}, give
\begin{equation}\label{ch13:equation:infinity_exterior_coarea_stress}
\begin{aligned}
E_\infty'(r)&=B(r),\\
\left(1-\frac m2\right)\bigl(E_\infty(r)-E_\infty(s)\bigr)
&=r\left(P(r)-\frac12B(r)\right)\\
&\quad-s\left(P(s)-\frac12B(s)\right).
\end{aligned}
\end{equation}
Define $\mathfrak c(s)=2sP(s)-sB(s)$. Multiplying the second identity by $2$ and rearranging yield
\begin{equation}\label{ch13:equation:infinity_exterior_inner_limit_identity}
\mathfrak c(s)
=2rP(r)-rB(r)-(2-m)\bigl(E_\infty(r)-E_\infty(s)\bigr).
\end{equation}
Fix $r$ and let $s\downarrow r_0$. The explicit hypothesis $u\in W^{1,2}(B_r\setminus\overline B_{r_0})$ yields $\int_{B_r\setminus\overline B_{r_0}}|du|^2dx<+\infty$; absolute continuity of this finite energy integral therefore yields
\begin{equation}\label{ch13:equation:infinity_exterior_inner_energy_vanishes}
E_\infty(s)=\int_{B_s\setminus\overline B_{r_0}}|du|^2dx
\longrightarrow0 .
\end{equation}
Consequently, the right-hand side of \eqref{ch13:equation:infinity_exterior_inner_limit_identity} has a finite limit, proving that the definition in Theorem~\ref{ch13:theorem:stress_flux_dini_blowdown} is legitimate and that
\begin{equation}\label{ch13:equation:infinity_exterior_inner_constant_value}
\mathfrak c_{r_0}
=\lim_{s\downarrow r_0}\mathfrak c(s)
=2rP(r)-rB(r)-(2-m)E_\infty(r).
\end{equation}
Equivalently, for every $r>r_0$, one has:
\begin{equation}\label{ch13:equation:infinity_exterior_boundary_relation}
rB(r)=2rP(r)+(m-2)E_\infty(r)-\mathfrak c_{r_0}.
\end{equation}
If $m>2$, differentiation of $H=r^{2-m}(E_\infty-\mathfrak c_{r_0}/(m-2))$ therefore yields
\begin{equation}\label{ch13:equation:infinity_exterior_H_derivative_mgt2}
\begin{aligned}
H'(r)
={}&(2-m)r^{1-m}E_\infty(r)+r^{2-m}B(r)
+\mathfrak c_{r_0}r^{1-m}\\
={}&r^{1-m}\left[(2-m)E_\infty(r)+rB(r)+\mathfrak c_{r_0}\right]
=2r^{2-m}P(r).
\end{aligned}
\end{equation}
If $m=2$, then $H=E_\infty+\mathfrak c_{r_0}\log(r/r_0)$, and \eqref{ch13:equation:infinity_exterior_boundary_relation} reads $rB(r)=2rP(r)-\mathfrak c_{r_0}$. Hence
\begin{equation}\label{ch13:equation:infinity_exterior_H_derivative_m2}
H'(r)=B(r)+\frac{\mathfrak c_{r_0}}r
=\frac{2rP(r)-\mathfrak c_{r_0}}r+\frac{\mathfrak c_{r_0}}r
=2P(r),
\end{equation}
which is exactly $2r^{2-m}P(r)$ when $m=2$. Before integrating up to the inner endpoint, we compute that endpoint value directly from its definition. For $m>2$, the finite inner stress constant, the convergence $r^{2-m}\to r_0^{2-m}$, and \eqref{ch13:equation:infinity_exterior_inner_energy_vanishes} give
\begin{equation}\label{ch13:equation:infinity_exterior_H_inner_value_mgt2}
\lim_{r\downarrow r_0}H(r)
=\lim_{r\downarrow r_0}r^{2-m}E_\infty(r)
-\lim_{r\downarrow r_0}\frac{r^{2-m}\mathfrak c_{r_0}}{m-2}
=-\frac{r_0^{2-m}\mathfrak c_{r_0}}{m-2}.
\end{equation}
For $m=2$, the same energy convergence and $\log(r/r_0)\to0$ give
\begin{equation}\label{ch13:equation:infinity_exterior_H_inner_value_m2}
\lim_{r\downarrow r_0}H(r)
=\lim_{r\downarrow r_0}E_\infty(r)
+\mathfrak c_{r_0}\lim_{r\downarrow r_0}\log\frac r{r_0}=0 .
\end{equation}
Thus the inner-end value $H(r_0)$ in the theorem exists and is finite in both dimensions. In both cases the kernel $k(\rho)=2\rho^{2-m}P(\rho)$ is nonnegative. For every $r_0<s<R$, the preceding differentiation formula and the fundamental theorem for smooth functions on $[s,R]$ yield
\begin{equation}\label{ch13:equation:infinity_exterior_kernel_compact_interval}
0\le\int_s^Rk(\rho)d\rho=H(R)-H(s)<+\infty .
\end{equation}
Letting $s\downarrow r_0$, monotone convergence on the left and the finite inner limit on the right give
\begin{equation}\label{ch13:equation:infinity_exterior_kernel_inner_interval}
0\le\int_{r_0}^Rk(\rho)d\rho=H(R)-H(r_0)<+\infty .
\end{equation}
In particular, $k$ is integrable on every $[r_0,R]$, and hence locally integrable on $[r_0,\infty)$.
The integrated and differential formulas are consequently
\begin{equation}\label{ch13:equation:infinity_H_integrated_identity}
H(r)-H(s)=2\int_s^r\rho^{2-m}P(\rho)d\rho,
\qquad
H'(\rho)=2\rho^{2-m}P(\rho)
\end{equation}
for almost every $\rho\ge s>r_0$. A zero-homogeneous exterior map provides a direct consistency check. If $u(r\sigma)=u_0(\sigma)$ and $c_\Sigma=\int_{\mathbb S^{m-1}}|d_\Sigma u_0|^2d\sigma$, then
\begin{equation}\label{ch13:equation:infinity_zero_homogeneous_consistency_input}
P(r)=0,
\qquad B(r)=c_\Sigma r^{m-3},
\qquad \mathfrak c_{r_0}=-c_\Sigma r_0^{m-2}.
\end{equation}
For $m>2$, direct integration and the definition of $H$ give
\begin{equation}\label{ch13:equation:infinity_zero_homogeneous_consistency_mgt2}
\begin{aligned}
E_\infty(r)&=c_\Sigma\int_{r_0}^rs^{m-3}ds
=\frac{c_\Sigma}{m-2}\left(r^{m-2}-r_0^{m-2}\right),\\
H(r)&=r^{2-m}\left[\frac{c_\Sigma}{m-2}
\left(r^{m-2}-r_0^{m-2}\right)+\frac{c_\Sigma r_0^{m-2}}{m-2}\right]
=\frac{c_\Sigma}{m-2}.
\end{aligned}
\end{equation}
For $m=2$, the same computation instead yields
\begin{equation}\label{ch13:equation:infinity_zero_homogeneous_consistency_m2}
E_\infty(r)=c_\Sigma\log\frac r{r_0},
\qquad
H(r)=c_\Sigma\log\frac r{r_0}-c_\Sigma\log\frac r{r_0}=0 .
\end{equation}
In both cases $H$ is constant and $H'=0$, exactly as required by $P=0$; the boundary correction therefore introduces no spurious zero-homogeneous flux. Define
\begin{equation}\label{ch13:equation:infinity_A_definition}
A(\rho):=\int_{\mathbb S^{m-1}}|\partial_ru(\rho\sigma)|^2d\sigma .
\end{equation}
Polar scaling on $\partial B_\rho$ yields
\begin{equation}\label{ch13:equation:infinity_P_A_relation}
g_{\partial B_\rho}=\rho^2g_{\mathbb S^{m-1}},
\qquad dS_{\partial B_\rho}(\rho\sigma)=\rho^{m-1}d\sigma,
\qquad
P(\rho)=\rho^{m-1}A(\rho),
\end{equation}
and therefore
\begin{equation}\label{ch13:equation:infinity_A_H_prime}
A(\rho)=\rho^{1-m}P(\rho)
=\frac{\rho^{m-2}H'(\rho)}{2\rho^{m-1}}
=\frac{H'(\rho)}{2\rho}.
\end{equation}
For $f_\rho(\sigma)=u(\rho\sigma)$, differentiation in the radial parameter yields
\begin{equation}\label{ch13:equation:infinity_trace_derivative}
\partial_\rho f_\rho(\sigma)=\partial_ru(\rho\sigma),
\qquad
\|\partial_\rho f_\rho\|_2=A(\rho)^{1/2}.
\end{equation}
On every compact interval $[r,R]\subset(r_0,\infty)$, the corresponding closed annulus is strictly exterior to the possibly nonsmooth inner boundary. Uniform continuity of $u$ and $\partial_ru$ on that annulus yields
\begin{equation}\label{ch13:equation:infinity_L2_path_continuity}
\|f_\rho-f_{\rho_0}\|_2^2
=\int_{\mathbb S^{m-1}}|u(\rho\sigma)-u(\rho_0\sigma)|^2d\sigma
\longrightarrow0
\end{equation}
and
\begin{equation}
\|\partial_\rho f_\rho-\partial_{\rho_0}f_{\rho_0}\|_2^2
=\int_{\mathbb S^{m-1}}|\partial_ru(\rho\sigma)-\partial_ru(\rho_0\sigma)|^2d\sigma
\longrightarrow0
\end{equation}
as $\rho\to\rho_0$. Hence $\rho\mapsto f_\rho$ is a continuous $L^2$-valued curve with a continuous Bochner-integrable derivative on $[r,R]$. This justifies both the vector-valued Newton--Leibniz formula and the subsequent pairing with arbitrary $L^2$ test functions.
For $r_0<r<R<\infty$, integrate this identity along the spherical path:
\begin{equation}\label{ch13:equation:infinity_trace_newton_leibniz}
f_R(\sigma)-f_r(\sigma)=\int_r^R\partial_\rho f_\rho(\sigma)d\rho .
\end{equation}
Taking the $L^2$ norm can be justified by duality. For every $\xi\in L^2(\mathbb S^{m-1};\mathbb R^Q)$, the following holds:
\begin{equation}\label{ch13:equation:infinity_minkowski_dual_pairing}
\begin{aligned}
\int_{\mathbb S^{m-1}}\langle f_R-f_r,\xi\rangle d\sigma
&=\int_r^R\int_{\mathbb S^{m-1}}
\langle\partial_\rho f_\rho,\xi\rangle d\sigma\,d\rho\\
&\le\|\xi\|_2\int_r^R\|\partial_\rho f_\rho\|_2d\rho .
\end{aligned}
\end{equation}
With $\xi=f_R-f_r$, this becomes
\begin{equation}
\|f_R-f_r\|_2^2
\le\|f_R-f_r\|_2\int_r^R\|\partial_\rho f_\rho\|_2d\rho .
\end{equation}
If the norm is nonzero, divide by it; if it is zero, the estimate is trivial. In either case, one has:
\begin{equation}\label{ch13:equation:infinity_trace_minkowski}
\|f_R-f_r\|_2
\le\int_r^R\|\partial_\rho f_\rho\|_2d\rho
=\int_r^RA(\rho)^{1/2}d\rho .
\end{equation}
Equation \eqref{ch13:equation:infinity_A_H_prime} converts this estimate to
\begin{equation}\label{ch13:equation:infinity_cauchy_by_H}
\|f_R-f_r\|_2
\le\frac1{\sqrt2}\int_r^R
\left(\frac{H'(\rho)}\rho\right)^{1/2}d\rho .
\end{equation}
Finiteness of the improper Dini integral means that
\begin{equation}
h(\rho):=\left(\frac{H'(\rho)}\rho\right)^{1/2}\ge0,
\qquad h\in L^1((r_0,\infty)).
\end{equation}
For $a_j\to\infty$, the integrands satisfy
\begin{equation}
0\le\mathbf 1_{(a_j,\infty)}h\le h,
\qquad
\mathbf 1_{(a_j,\infty)}(\rho)h(\rho)\longrightarrow0
\quad\text{for every fixed }\rho .
\end{equation}
Dominated convergence therefore yields
\begin{equation}\label{ch13:equation:infinity_dini_tail}
\lim_{a\to\infty}\int_a^{\infty}
\left(\frac{H'(\rho)}\rho\right)^{1/2}d\rho
=\lim_{a\to\infty}\int_{r_0}^{\infty}\mathbf 1_{(a,\infty)}h\,d\rho=0 .
\end{equation}
Hence, for every $\eta>0$, there is $a_\eta>r_0$ such that
\begin{equation}\label{ch13:equation:infinity_cauchy_smallness}
R>r\ge a_\eta
\quad\Longrightarrow\quad
\|f_R-f_r\|_2
\le\frac1{\sqrt2}\int_{a_\eta}^{\infty}
\left(\frac{H'(\rho)}\rho\right)^{1/2}d\rho<\eta .
\end{equation}
Choose any sequence $R_j\to\infty$. The Cauchy estimate makes $f_{R_j}$ a Cauchy sequence in the complete space $L^2(\mathbb S^{m-1};\mathbb R^Q)$; consequently, there is $f_\infty$ such that
\begin{equation}\label{ch13:equation:infinity_sequence_limit}
f_{R_j}\longrightarrow f_\infty
\quad\text{in }L^2(\mathbb S^{m-1};\mathbb R^Q).
\end{equation}
For arbitrary $R,R_j\ge a_\eta$, the Cauchy bound and the triangle inequality yield
\begin{equation}\label{ch13:equation:infinity_full_limit_triangle}
\|f_R-f_\infty\|_2
\le\|f_R-f_{R_j}\|_2+\|f_{R_j}-f_\infty\|_2
\le\eta+\|f_{R_j}-f_\infty\|_2 .
\end{equation}
Letting $j\to\infty$ yields $\|f_R-f_\infty\|_2\le\eta$ for $R\ge a_\eta$. Since $\eta$ is arbitrary, this proves the full continuous-parameter limit
\begin{equation}\label{ch13:equation:infinity_full_trace_limit}
f_\infty=\lim_{R\to\infty}f_R
\quad\text{in }L^2(\mathbb S^{m-1};\mathbb R^Q).
\end{equation}
To verify that $f_\infty$ is $N$-valued almost everywhere, choose $R_j\to\infty$. Strong $L^2$ convergence yields a subsequence $R_{j_k}$ for which
\begin{equation}\label{ch13:equation:infinity_Nvalued_subsequence}
f_{R_{j_k}}(\sigma)\longrightarrow f_\infty(\sigma)
\qquad\text{for almost every }\sigma .
\end{equation}
Since each $f_{R_{j_k}}(\sigma)=u(R_{j_k}\sigma)$ belongs to the closed set $N\subset\mathbb R^Q$, its pointwise limit does also. Thus
\begin{equation}\label{ch13:equation:infinity_Nvalued_distance}
\operatorname{dist}(f_\infty(\sigma),N)=0,
\qquad f_\infty(\sigma)\in N
\qquad\text{for almost every }\sigma .
\end{equation}
Uniqueness follows by applying the triangle inequality to any two candidate limits and using the same arbitrarily small Cauchy tail.
Fixing $r$, continuity of the norm yields
\begin{equation}
\|f_r-f_\infty\|_2
=\lim_{R\to\infty}\|f_R-f_r\|_2
\le\frac1{\sqrt2}\lim_{R\to\infty}\int_r^R
\left(\frac{H'(\rho)}\rho\right)^{1/2}d\rho .
\end{equation}
Monotone convergence identifies the last limit with the improper integral; consequently, this yields:
\begin{equation}\label{ch13:equation:infinity_trace_error_bound}
\|f_r-f_\infty\|_2
\le\frac1{\sqrt2}\int_r^{\infty}
\left(\frac{H'(\rho)}\rho\right)^{1/2}d\rho .
\end{equation}

Now assume in addition that $H$ is bounded. Fix the annulus $A=B_2\setminus\overline B_{1/2}$, and let $R_j\to\infty$ be a sequence for which
\begin{equation}\label{ch13:equation:infinity_rescaled_map}
u_j(x):=u(R_jx)\rightharpoonup\varphi(x)
\quad\text{weakly in }W^{1,2}(A,N).
\end{equation}
For all sufficiently large $j$, these maps are defined on $A$. Their differential and the change of variables $y=R_jx$ satisfy
\begin{equation}
du_j(x)=R_jdu(R_jx),
\qquad
|du_j(x)|^2=R_j^2|du(R_jx)|^2,
\qquad
dx=R_j^{-m}dy .
\end{equation}
The fixed-annulus energy is first written as
\begin{equation}\label{ch13:equation:infinity_rescaled_energy}
\begin{aligned}
\int_A|du_j|^2dx
&=R_j^{2-m}\int_{B_{2R_j}\setminus B_{R_j/2}}|du(y)|^2dy\\
&=R_j^{2-m}\bigl(E_\infty(2R_j)-E_\infty(R_j/2)\bigr).
\end{aligned}
\end{equation}
If $m>2$, then $E_\infty(r)=r^{m-2}H(r)+\mathfrak c_{r_0}/(m-2)$; the two equal boundary constants cancel in the difference, giving
\begin{equation}\label{ch13:equation:infinity_rescaled_energy_mgt2}
\int_A|du_j|^2dx
=2^{m-2}H(2R_j)-2^{2-m}H(R_j/2).
\end{equation}
If $m=2$, then $E_\infty(r)=H(r)-\mathfrak c_{r_0}\log(r/r_0)$, and hence
\begin{equation}\label{ch13:equation:infinity_rescaled_energy_m2}
\int_A|du_j|^2dx
=H(2R_j)-H(R_j/2)-\mathfrak c_{r_0}\log4 .
\end{equation}
In either case, boundedness of $H$ and finiteness of the fixed constant $\mathfrak c_{r_0}$ make the right-hand side bounded independently of $j$; no nonnegativity of $H$ itself is needed. For the ambient $\mathbb R^Q$-valued maps, put $A_{\mathrm{tr}}:=B_{3/2}\setminus\overline B_1$, whose closure is contained in $A$. The unit sphere is the inner boundary component of $A_{\mathrm{tr}}$. Compose the restriction $W^{1,2}(A)\to W^{1,2}(A_{\mathrm{tr}})$ with the bounded trace operator $W^{1,2}(A_{\mathrm{tr}})\to L^2(\partial A_{\mathrm{tr}})$, and then restrict the boundary trace to $\mathbb S^{m-1}\subset\partial A_{\mathrm{tr}}$. This defines a bounded interior-sphere trace on $W^{1,2}(A)$. If $C_{\mathrm{tr},A}$ is its norm, then
\begin{equation}
\|\operatorname{tr}v\|_{L^2(\mathbb S^{m-1};\mathbb R^Q)}^2
=\sum_{\alpha=1}^Q\|\operatorname{tr}v^\alpha\|_{L^2(\mathbb S^{m-1})}^2
\le C_{\mathrm{tr},A}^2\|v\|_{W^{1,2}(A;\mathbb R^Q)}^2 .
\end{equation}
For $\xi\in L^2(\mathbb S^{m-1};\mathbb R^Q)$, define the bounded trace functional
\begin{equation}\label{ch13:equation:infinity_trace_functional}
\Lambda_\xi(v)=\int_{\mathbb S^{m-1}}
\langle\operatorname{tr}v,\xi\rangle d\sigma,
\qquad
|\Lambda_\xi(v)|
\le\|\operatorname{tr}\|\,\|v\|_{W^{1,2}}\|\xi\|_2 .
\end{equation}
Weak convergence $u_j\rightharpoonup\varphi$ implies $\Lambda_\xi(u_j)\to\Lambda_\xi(\varphi)$. Since $\operatorname{tr}u_j=f_{R_j}$ and $f_{R_j}\to f_\infty$ strongly in $L^2$, the following holds:
\begin{equation}\label{ch13:equation:infinity_trace_pairing_limit}
\int_{\mathbb S^{m-1}}\langle f_{R_j},\xi\rangle d\sigma
\longrightarrow
\int_{\mathbb S^{m-1}}\langle f_\infty,\xi\rangle d\sigma
=\int_{\mathbb S^{m-1}}\langle\operatorname{tr}\varphi,\xi\rangle d\sigma .
\end{equation}
Therefore
\begin{equation}\label{ch13:equation:infinity_trace_arbitrary_test}
\int_{\mathbb S^{m-1}}
\langle\operatorname{tr}\varphi-f_\infty,\xi\rangle d\sigma=0
\qquad\text{for every }\xi\in L^2 .
\end{equation}
Taking $\xi=\operatorname{tr}\varphi-f_\infty$ yields
\begin{equation}\label{ch13:equation:infinity_weak_trace_identification}
\|\operatorname{tr}_{\mathbb S^{m-1}}\varphi-f_\infty\|_2^2=0,
\qquad\text{and hence}\qquad
\operatorname{tr}_{\mathbb S^{m-1}}\varphi=f_\infty
\quad\text{almost everywhere}.
\end{equation}
To make the zero-homogeneity step precise on $A$, set $\mathcal R=(1/2,2)$ and define
\begin{equation}\label{ch13:equation:infinity_zero_homogeneous_null_set}
Z:=\{(s,\sigma)\in\mathcal R\times\mathbb S^{m-1}:
\varphi(s\sigma)\ne\varphi(\sigma)\}.
\end{equation}
Zero homogeneity says that $Z$ has product measure zero. Fubini's theorem therefore yields
\begin{equation}\label{ch13:equation:infinity_zero_homogeneous_fubini}
0=\int_{\mathbb S^{m-1}}\int_{\mathcal R}\mathbf 1_Z(s,\sigma)\,ds\,d\sigma
=\int_{\mathbb S^{m-1}}\mathcal L^1\{s:\mathbf 1_Z(s,\sigma)=1\}\,d\sigma .
\end{equation}
Thus there is a full-measure angular set $\mathcal S_1$ such that, for every $\sigma\in\mathcal S_1$, $\varphi(s\sigma)=\varphi(\sigma)$ for almost every $s\in\mathcal R$. A second full-measure set $\mathcal S_2$ is supplied by the trace identification
\begin{equation}\label{ch13:equation:infinity_trace_good_angles}
\varphi(\sigma)=\operatorname{tr}\varphi(\sigma)=f_\infty(\sigma)
\qquad(\sigma\in\mathcal S_2).
\end{equation}
For every $\sigma\in\mathcal S_1\cap\mathcal S_2$, which is again a full-measure angular set, combining the two equalities yields
\begin{equation}\label{ch13:equation:infinity_zero_homogeneous_recovery}
\begin{aligned}
\varphi(s\sigma)&=f_\infty(\sigma)
&&\quad\text{for almost every }(s,\sigma)\in\mathcal R\times\mathbb S^{m-1},\\
\varphi(x)&=f_\infty(x/|x|)
&&\quad\text{for almost every }x\in A.
\end{aligned}
\end{equation}
The last conversion uses $dx=s^{m-1}ds\,d\sigma$ and $2^{1-m}\le s^{m-1}\le2^{m-1}$ on $\mathcal R$; consequently, the polar change of variables neither creates nor removes null sets.
Accordingly, any two zero-homogeneous weak subsequential blow-downs $\varphi_1,\varphi_2$ satisfy
\begin{equation}\label{ch13:equation:infinity_two_blowdowns_agree}
\varphi_1(x)=f_\infty(x/|x|)=\varphi_2(x)
\qquad\text{for almost every }x,
\end{equation}
which completes the proof.
\end{proof}

\begin{proposition}
\label{ch13:proposition:nontrivial_exterior_dini_realization}
Let $m\ge3$ and $0<\eta<\pi/6$. There are a smooth function $\beta_\eta:[0,\infty)\to(-\pi/6,\pi/6)$ and constants $C_{\eta,m},\kappa_{\eta,m}>0$ such that $\beta_\eta(0)=\eta$, $\beta_\eta'(0)=0$, and
\[
\beta_\eta''+(m-2)\beta_\eta'+(m-1)\sin\beta_\eta\cos\beta_\eta=0,
\qquad
|\beta_\eta(t)|+|\beta_\eta'(t)|\le C_{\eta,m}e^{-\kappa_{\eta,m}t}.
\]
Write $\beta_\eta$ as $\beta$ and define $u_\eta$ on $\{x\in\mathbb R^m:|x|>1\}$ by
\[
u_\eta(r\sigma)=\bigl(\cos\beta(\log r)\,\sigma,\ \sin\beta(\log r)\bigr)
\in\mathbb S^m\subset\mathbb R^{m+1},
\qquad r>1,\quad \sigma\in\mathbb S^{m-1}.
\]
Then $u_\eta$ is a smooth stationary harmonic map. With $E_\infty,H,P$ as in Theorem~\ref{ch13:theorem:stress_flux_dini_blowdown} and $r_0=1$, it satisfies
\[
P(r)=|\mathbb S^{m-1}|r^{m-3}\beta_t(\log r)^2,
\qquad
H'(r)=2|\mathbb S^{m-1}|r^{-1}\beta_t(\log r)^2,
\]
\[
\mathcal D_\infty
=\sqrt{2|\mathbb S^{m-1}|}\int_0^\infty|\beta_t(t)|\,dt<+\infty .
\]
Furthermore, the normalized energy has the exact closed form and limit
\[
H(e^t)=\frac{|\mathbb S^{m-1}|}{m-2}
\left[(m-1)\cos^2\beta(t)-\beta_t(t)^2\right],
\qquad
\lim_{r\to\infty}H(r)=\frac{m-1}{m-2}|\mathbb S^{m-1}|,
\]
and $H'\not\equiv0$. Moreover, the spherical traces have the nonconstant limit
\[
f_\infty(\sigma)=(\sigma,0),
\qquad
\|f_r-f_\infty\|_2^2
=2|\mathbb S^{m-1}|\bigl(1-\cos\beta(\log r)\bigr)
\longrightarrow0 .
\]
\end{proposition}
\begin{proof}
Our argument first constructs the radial profile, then verifies the harmonic-map equation, and finally computes every quantity entering the exterior criterion.

Put $a=m-2\ge1$, $b=m-1\ge2$, and $V(\beta)=\frac b2\sin^2\beta$. The scalar initial-value problem is
\begin{equation}\label{ch13:equation:exterior_realization_ode}
\beta''+a\beta'+b\sin\beta\cos\beta=0,
\qquad
\beta(0)=\eta,
\qquad
\beta'(0)=0 .
\end{equation}
On every interval on which the solution exists, define its mechanical energy by
\begin{equation}\label{ch13:equation:exterior_realization_mechanical_energy}
\mathcal E_0(t):=\frac12\beta'(t)^2+V(\beta(t)).
\end{equation}
Differentiation and substitution of \eqref{ch13:equation:exterior_realization_ode} give
\begin{equation}\label{ch13:equation:exterior_realization_mechanical_dissipation}
\begin{aligned}
\mathcal E_0'
&=\beta'\beta''+V'(\beta)\beta'\\
&=\beta'\bigl(-a\beta'-V'(\beta)\bigr)+V'(\beta)\beta'
=-a\beta'^2\le0 .
\end{aligned}
\end{equation}
Consequently,
\begin{equation}\label{ch13:equation:exterior_realization_energy_well}
\frac12\beta'(t)^2+V(\beta(t))
\le \mathcal E_0(0)=V(\eta)<V(\pi/6).
\end{equation}
The function $V$ is strictly increasing on $[0,\pi/2]$. If $|\beta(t)|=\pi/6$ occurred, then evenness of $V$ would force $V(\beta(t))=V(\pi/6)$, contrary to \eqref{ch13:equation:exterior_realization_energy_well}. Thus
\begin{equation}\label{ch13:equation:exterior_realization_invariant_strip}
|\beta(t)|<\pi/6,
\qquad
|\beta'(t)|\le\sqrt{2V(\eta)}
\end{equation}
on the whole maximal interval. These bounds prevent finite-time blow-up of $(\beta,\beta')$; consequently, the solution exists for every $t\ge0$.

The exponential rate requires a coercive Lyapunov functional rather than only the dissipation in \eqref{ch13:equation:exterior_realization_mechanical_dissipation}. On $[-\pi/6,\pi/6]$, the elementary bounds
\begin{equation}\label{ch13:equation:exterior_realization_trig_bounds}
\frac{\sin\beta}{\beta}\ge\frac3\pi,
\qquad
\cos\beta\ge\frac{\sqrt3}{2},
\qquad
\sin^2\beta\le\beta^2
\end{equation}
hold, with the quotient at $\beta=0$ interpreted as its limit $1$. They imply
\begin{equation}\label{ch13:equation:exterior_realization_potential_two_sided}
\frac{9b}{2\pi^2}\beta^2
\le V(\beta)\le\frac b2\beta^2
\end{equation}
and
\begin{equation}\label{ch13:equation:exterior_realization_radial_potential_coercivity}
\beta V'(\beta)
=b\beta\sin\beta\cos\beta
\ge\frac{3\sqrt3}{2\pi}b\beta^2
\ge\frac b2\beta^2 .
\end{equation}
Now define
\begin{equation}\label{ch13:equation:exterior_realization_lyapunov_definition}
\mathcal E(t):=\frac12\beta'^2+\frac12\beta\beta'
+V(\beta)+\frac a4\beta^2 .
\end{equation}
Using $\frac12\beta\beta'\ge-\frac14(\beta^2+\beta'^2)$ and \eqref{ch13:equation:exterior_realization_potential_two_sided} yields the lower bound
\begin{equation}\label{ch13:equation:exterior_realization_lyapunov_lower}
\begin{aligned}
\mathcal E
&\ge\frac14\beta'^2
+\left(\frac{a-1}{4}+\frac{9b}{2\pi^2}\right)\beta^2\\
&\ge\frac14\beta'^2+\frac{9b}{2\pi^2}\beta^2 .
\end{aligned}
\end{equation}
The opposite estimate follows from $\frac12\beta\beta'\le\frac14(\beta^2+\beta'^2)$ and $V\le b\beta^2/2$:
\begin{equation}\label{ch13:equation:exterior_realization_lyapunov_upper}
\mathcal E
\le\frac34\beta'^2+\frac{a+2b+1}{4}\beta^2 .
\end{equation}
Next, direct differentiation of \eqref{ch13:equation:exterior_realization_lyapunov_definition} produces
\begin{equation}\label{ch13:equation:exterior_realization_lyapunov_derivative_raw}
\begin{aligned}
\mathcal E'
={}&\beta'(-a\beta'-V')+\frac12\beta'^2
+\frac12\beta(-a\beta'-V')\\
&+V'\beta'+\frac a2\beta\beta'\\
={}&-\left(a-\frac12\right)\beta'^2-\frac12\beta V'(\beta).
\end{aligned}
\end{equation}
Applying \eqref{ch13:equation:exterior_realization_radial_potential_coercivity} yields
\begin{equation}\label{ch13:equation:exterior_realization_lyapunov_derivative_bound}
\mathcal E'
\le-\left(a-\frac12\right)\beta'^2-\frac b4\beta^2 .
\end{equation}
Define the positive exponent explicitly by
\begin{equation}\label{ch13:equation:exterior_realization_kappa_definition}
\kappa_{\eta,m}=\kappa_m:=
\min\left\{\frac{2}{3}\left(a-\frac12\right),
\frac{b}{2(a+2b+1)}\right\}>0 .
\end{equation}
Comparison of \eqref{ch13:equation:exterior_realization_lyapunov_upper} with \eqref{ch13:equation:exterior_realization_lyapunov_derivative_bound}, term by term, proves
\begin{equation}\label{ch13:equation:exterior_realization_lyapunov_comparison}
\mathcal E'+2\kappa_m\mathcal E\le0 .
\end{equation}
Hence the derivative of $e^{2\kappa_mt}\mathcal E(t)$ is nonpositive, and therefore
\begin{equation}\label{ch13:equation:exterior_realization_lyapunov_decay}
\mathcal E(t)\le\mathcal E(0)e^{-2\kappa_mt}
=V(\eta)e^{-2\kappa_mt}
\le\frac b2\eta^2e^{-2\kappa_mt}.
\end{equation}
Combining this decay with \eqref{ch13:equation:exterior_realization_lyapunov_lower} yields
\begin{equation}\label{ch13:equation:exterior_realization_beta_derivative_decay}
|\beta'(t)|\le2\sqrt{V(\eta)}\,e^{-\kappa_mt},
\qquad
|\beta(t)|\le\frac{\pi}{3}\sqrt{\frac{2V(\eta)}b}\,e^{-\kappa_mt}.
\end{equation}
Because $V(\eta)\le b\eta^2/2$, the asserted exponential bound holds with the completely explicit constant
\begin{equation}\label{ch13:equation:exterior_realization_C_definition}
C_{\eta,m}:=\left(2\sqrt{\frac b2}+\frac\pi3\right)\eta .
\end{equation}

Turning to the map, for every radial variable $\rho>1$ we abbreviate the radial derivative of the composite profile by
\begin{equation}\label{ch13:equation:exterior_realization_radial_profile_notation}
\beta_\rho:=\frac{d}{d\rho}\bigl[\beta(\log\rho)\bigr]
=\rho^{-1}\beta_t(\log\rho),
\qquad \beta_t:=\frac{d\beta}{dt},
\end{equation}
with $r$ or $s$ in place of $\rho$ below. Introduce $\alpha(r)=\pi/2-\beta(\log r)$ and
\begin{equation}\label{ch13:equation:exterior_realization_alpha_map}
u_\eta(r\sigma)=(\sin\alpha(r)\sigma,\cos\alpha(r)) .
\end{equation}
For any smooth radial function $\alpha$, direct polar differentiation yields
\begin{equation}\label{ch13:equation:exterior_realization_polar_laplacian_components}
\begin{aligned}
\Delta(\sin\alpha\,\sigma_j)
={}&\sigma_j\left[\cos\alpha\left(\alpha''+\frac{m-1}{r}\alpha'\right)
-\frac{m-1}{r^2}\sin\alpha\right]\\
&-\alpha'^2\sin\alpha\,\sigma_j,\\
\Delta\cos\alpha
={}&-\sin\alpha\left(\alpha''+\frac{m-1}{r}\alpha'\right)
-\alpha'^2\cos\alpha .
\end{aligned}
\end{equation}
Here we used $\Delta\sigma_j=-(m-1)r^{-2}\sigma_j$ and $\langle\nabla\alpha,\nabla\sigma_j\rangle=0$. Set
\begin{equation}\label{ch13:equation:exterior_realization_frame}
\Phi_\alpha=(\cos\alpha\,\sigma,-\sin\alpha),
\qquad
(\sigma,0)=\sin\alpha\,u_\eta+\cos\alpha\,\Phi_\alpha .
\end{equation}
The vectorial Laplacian can then be decomposed into tangent and normal components at $\mathbb S^m$:
\begin{equation}\label{ch13:equation:exterior_realization_tangent_normal_laplacian}
\begin{aligned}
\Delta u_\eta
={}&\left[\alpha''+\frac{m-1}{r}\alpha'
-\frac{m-1}{r^2}\sin\alpha\cos\alpha\right]\Phi_\alpha\\
&-\left[\alpha'^2+\frac{m-1}{r^2}\sin^2\alpha\right]u_\eta .
\end{aligned}
\end{equation}
The second term is normal to the sphere, while $\Phi_\alpha$ is tangent. Harmonicity into $\mathbb S^m$ is therefore equivalent to
\begin{equation}\label{ch13:equation:exterior_realization_alpha_harmonic_equation}
\alpha''+\frac{m-1}{r}\alpha'
-\frac{m-1}{r^2}\sin\alpha\cos\alpha=0 .
\end{equation}
Since $\alpha=\pi/2-\beta$, equation \eqref{ch13:equation:exterior_realization_ode} and $t=\log r$ yield
\begin{equation}\label{ch13:equation:exterior_realization_beta_to_log}
\beta_r=r^{-1}\beta_t,
\qquad
\beta_{rr}=r^{-2}(\beta_{tt}-\beta_t),
\end{equation}
and hence
\begin{equation}\label{ch13:equation:exterior_realization_beta_radial_equation}
\beta_{rr}+\frac{m-1}{r}\beta_r
+\frac{m-1}{r^2}\sin\beta\cos\beta
=r^{-2}\left[\beta_{tt}+a\beta_t+b\sin\beta\cos\beta\right]=0 .
\end{equation}
Substituting $\alpha_r=-\beta_r$ and $\sin\alpha\cos\alpha=\sin\beta\cos\beta$ into \eqref{ch13:equation:exterior_realization_alpha_harmonic_equation} proves that $u_\eta$ is harmonic. Smooth harmonic maps are stationary under compactly supported domain variations in $\{r>1\}$; consequently, $u_\eta$ belongs to the exterior stationary class.

The orthogonality relations in \eqref{ch13:equation:exterior_realization_frame} also give the exact energy and radial flux:
\begin{equation}\label{ch13:equation:exterior_realization_energy_density}
|du_\eta|^2=\beta_r^2+\frac{m-1}{r^2}\cos^2\beta,
\qquad
|\partial_ru_\eta|^2=\beta_r^2,
\end{equation}
and
\begin{equation}\label{ch13:equation:exterior_realization_P_exact}
P(r)=|\mathbb S^{m-1}|r^{m-1}\beta_r^2 .
\end{equation}
At the inner radius, $\beta_r(1)=\beta_t(0)=0$, whereas \eqref{ch13:equation:exterior_realization_energy_density} yields
\begin{equation}\label{ch13:equation:exterior_realization_inner_stress_constant}
P(1)=0,
\qquad
B(1)=(m-1)|\mathbb S^{m-1}|\cos^2\eta,
\qquad
\mathfrak c_1=-B(1).
\end{equation}
Thus the precise normalized energy in the exterior theorem is
\begin{equation}\label{ch13:equation:exterior_realization_H_definition_explicit}
H(r)=r^{2-m}\left(E_\infty(r)+
\frac{m-1}{m-2}|\mathbb S^{m-1}|\cos^2\eta\right).
\end{equation}
The exterior monotonicity formula proved above consequently yields
\begin{equation}\label{ch13:equation:exterior_realization_Hprime_exact}
H'(r)=2r^{2-m}P(r)
=2|\mathbb S^{m-1}|r\beta_r^2
=2|\mathbb S^{m-1}|r^{-1}\beta_t(\log r)^2 .
\end{equation}
Using $dr/r=dt$ and the decay in \eqref{ch13:equation:exterior_realization_beta_derivative_decay}, we obtain
\begin{equation}\label{ch13:equation:exterior_realization_Dini_exact}
\begin{aligned}
\mathcal D_\infty
&=\int_1^\infty\left(\frac{H'(r)}r\right)^{1/2}dr\\
&=\sqrt{2|\mathbb S^{m-1}|}\int_1^\infty|\beta_r|\,dr\\
&=\sqrt{2|\mathbb S^{m-1}|}\int_0^\infty|\beta_t(t)|\,dt\\
&\le2\sqrt{2|\mathbb S^{m-1}|V(\eta)}\,\kappa_m^{-1}<+\infty .
\end{aligned}
\end{equation}
If $H'$ vanished identically, then \eqref{ch13:equation:exterior_realization_Hprime_exact} would imply $\beta_t\equiv0$; equation \eqref{ch13:equation:exterior_realization_ode} would then force $\sin\beta\cos\beta\equiv0$, contradicting $\beta(0)=\eta\in(0,\pi/6)$. Thus the constructed path has nonzero radial flux.

It remains to compute the normalized energy. Tonelli's theorem and \eqref{ch13:equation:exterior_realization_energy_density} give
\begin{equation}\label{ch13:equation:exterior_realization_E_integral}
E_\infty(r)=|\mathbb S^{m-1}|\int_1^r
\left[s^{m-1}\beta_s^2+(m-1)s^{m-3}\cos^2\beta\right]ds .
\end{equation}
Since $(m-1)\int_1^rs^{m-3}ds=\frac{m-1}{m-2}(r^{m-2}-1)$, this can be rewritten as
\begin{equation}\label{ch13:equation:exterior_realization_E_split}
\begin{aligned}
E_\infty(r)=|\mathbb S^{m-1}|\Bigg[\frac{m-1}{m-2}(r^{m-2}-1)
&+\int_1^rs^{m-1}\beta_s^2ds\\
&-(m-1)\int_1^rs^{m-3}\sin^2\beta\,ds\Bigg].
\end{aligned}
\end{equation}
As an independent check of the flux formula, write $t=\log r$, $a=m-2$, $b=m-1$, and define
\begin{equation}\label{ch13:equation:exterior_realization_log_energy_primitive}
I(t):=\int_0^t e^{a\tau}\left[\beta_\tau(\tau)^2+b\cos^2\beta(\tau)\right]d\tau .
\end{equation}
The substitution $s=e^\tau$ in \eqref{ch13:equation:exterior_realization_E_integral} yields $E_\infty(e^t)=|\mathbb S^{m-1}|I(t)$. The ODE implies the exact primitive identity
\begin{equation}\label{ch13:equation:exterior_realization_primitive_identity}
aI(t)=e^{at}\left[b\cos^2\beta(t)-\beta_t(t)^2\right]-b\cos^2\eta .
\end{equation}
Indeed, both sides vanish at $t=0$. If $G(t)=b\cos^2\beta-\beta_t^2$, then \eqref{ch13:equation:exterior_realization_ode} yields
\begin{equation}\label{ch13:equation:exterior_realization_G_derivative}
\begin{aligned}
G'
&=-2b\sin\beta\cos\beta\,\beta_t-2\beta_t\beta_{tt}\\
&=-2b\sin\beta\cos\beta\,\beta_t
-2\beta_t\left[-a\beta_t-b\sin\beta\cos\beta\right]
=2a\beta_t^2 .
\end{aligned}
\end{equation}
Consequently,
\begin{equation}\label{ch13:equation:exterior_realization_primitive_derivative_check}
\begin{aligned}
\frac{d}{dt}\left[aI-e^{at}G+b\cos^2\eta\right]
&=ae^{at}(\beta_t^2+b\cos^2\beta)-e^{at}(aG+G')\\
&=ae^{at}\left[\beta_t^2+b\cos^2\beta
-(b\cos^2\beta-\beta_t^2)-2\beta_t^2\right]=0,
\end{aligned}
\end{equation}
which proves \eqref{ch13:equation:exterior_realization_primitive_identity}. Differentiating \eqref{ch13:equation:exterior_realization_H_definition_explicit} in the logarithmic variable and substituting this primitive identity yield
\begin{equation}\label{ch13:equation:exterior_realization_H_t_independent_check}
\begin{aligned}
\frac{d}{dt}H(e^t)
&=|\mathbb S^{m-1}|e^{-at}\left[I'(t)-aI(t)-b\cos^2\eta\right]\\
&=|\mathbb S^{m-1}|e^{-at}\left[e^{at}(\beta_t^2+b\cos^2\beta)
-e^{at}(b\cos^2\beta-\beta_t^2)\right]\\
&=2|\mathbb S^{m-1}|\beta_t^2 .
\end{aligned}
\end{equation}
Since $d/dt=r\,d/dr$, this is precisely \eqref{ch13:equation:exterior_realization_Hprime_exact}; the direct ODE calculation therefore confirms both the boundary constant and the flux sign. In fact, substituting \eqref{ch13:equation:exterior_realization_primitive_identity} back into \eqref{ch13:equation:exterior_realization_H_definition_explicit} yields the closed form
\begin{equation}\label{ch13:equation:exterior_realization_H_closed_form}
\begin{aligned}
H(e^t)
&=|\mathbb S^{m-1}|e^{-at}\left[I(t)+\frac ba\cos^2\eta\right]\\
&=\frac{|\mathbb S^{m-1}|}{a}G(t)
=\frac{|\mathbb S^{m-1}|}{m-2}
\left[(m-1)\cos^2\beta(t)-\beta_t(t)^2\right].
\end{aligned}
\end{equation}
This formula makes the energy boundedness immediate and independently yields the value $|\mathbb S^{m-1}|(m-1)/(m-2)$ in the limit $t\to\infty$. It also agrees with the initial value $H(1)=|\mathbb S^{m-1}|(m-1)\cos^2\eta/(m-2)$ because $\beta_t(0)=0$.

The exponential decay, written in the radial variable, becomes
\begin{equation}\label{ch13:equation:exterior_realization_radial_decay}
|\beta(\log s)|\le C_{\eta,m}s^{-\kappa_m},
\qquad
|\beta_s|\le C_{\eta,m}s^{-1-\kappa_m}.
\end{equation}
Both remainder integrands in \eqref{ch13:equation:exterior_realization_E_split} are therefore $O(s^{m-3-2\kappa_m})$. Without excluding the borderline radial integral, we use the uniform bound
\begin{equation}\label{ch13:equation:exterior_realization_remainder_trichotomy}
\int_1^rs^{m-3-2\kappa_m}ds
\le C\left(1+\log r+r^{m-2-2\kappa_m}\right)
\qquad(r\ge1).
\end{equation}
Multiplication by $r^{2-m}$ makes each term on the right tend to zero because $m>2$ and $\kappa_m>0$. The additional boundary term in \eqref{ch13:equation:exterior_realization_H_definition_explicit} is also a constant multiple of $r^{2-m}$ and therefore has the same zero limit. Hence
\begin{equation}\label{ch13:equation:exterior_realization_H_limit}
\begin{aligned}
\lim_{r\to\infty}H(r)
&=|\mathbb S^{m-1}|\lim_{r\to\infty}
\left[\frac{m-1}{m-2}(1-r^{2-m})+o(1)\right]\\
&=\frac{m-1}{m-2}|\mathbb S^{m-1}|.
\end{aligned}
\end{equation}

Finally, the spherical trace is $f_r(\sigma)=(\cos\beta\,\sigma,\sin\beta)$, whereas $f_\infty(\sigma)=(\sigma,0)$. Their ambient squared distance is
\begin{equation}\label{ch13:equation:exterior_realization_trace_pointwise_distance}
\begin{aligned}
|f_r(\sigma)-f_\infty(\sigma)|^2
&=(\cos\beta-1)^2|\sigma|^2+\sin^2\beta\\
&=2-2\cos\beta
=4\sin^2\frac\beta2 .
\end{aligned}
\end{equation}
Integration over the unit sphere proves the exact formula
\begin{equation}\label{ch13:equation:exterior_realization_trace_error_exact}
\|f_r-f_\infty\|_2^2
=2|\mathbb S^{m-1}|\left(1-\cos\beta(\log r)\right)
\longrightarrow0 .
\end{equation}
Because $\sigma\mapsto(\sigma,0)$ is nonconstant on $\mathbb S^{m-1}$, the limiting tangent trace is nonconstant; because $\beta$ is not identically zero and $\beta(0)=\eta$, the trace family itself is not the constant zero-homogeneous path. All assertions in the proposition have now been verified.
\end{proof}

\begin{theorem}\label{ch13:theorem:infinity_singularity_classify}
Define $\alpha^*(u)=\inf\{\alpha:\limsup_{R\to\infty}R^{-\alpha}E(R)<\infty\}$. For $u=[x^1]$ on $\mathbb R^m$, $\alpha^*(u)=m$.
\end{theorem}
\begin{proof}
For the coordinate circle map, Theorem~\ref{ch13:theorem:eps_regularity_local} yields
\begin{equation}\label{ch13:equation:growth_index_energy_input}
E(R)=\omega_mR^m,
\qquad\omega_m>0 .
\end{equation}
Consequently, for every real $\alpha$, one has:
\begin{equation}\label{ch13:equation:growth_index_exact_quotient}
R^{-\alpha}E(R)=\omega_mR^{m-\alpha}.
\end{equation}
There are three exhaustive cases. If $\alpha>m$, then $m-\alpha<0$ and
\begin{equation}\label{ch13:equation:growth_index_alpha_large}
\lim_{R\to\infty}R^{-\alpha}E(R)
=\lim_{R\to\infty}\omega_mR^{m-\alpha}=0 .
\end{equation}
If $\alpha=m$, then
\begin{equation}\label{ch13:equation:growth_index_alpha_equal}
R^{-m}E(R)=\omega_m
\qquad\text{for every }R>0.
\end{equation}
Consequently, the upper limit is the finite number $\omega_m$. If $\alpha<m$, then $m-\alpha>0$ and
\begin{equation}\label{ch13:equation:growth_index_alpha_small}
\lim_{R\to\infty}R^{-\alpha}E(R)
=\lim_{R\to\infty}\omega_mR^{m-\alpha}=+\infty .
\end{equation}
Hence the admissible exponent set is exactly
\begin{equation}\label{ch13:equation:growth_index_admissible_set}
\{\alpha\in\mathbb R:\limsup_{R\to\infty}R^{-\alpha}E(R)<+\infty\}
=[m,\infty).
\end{equation}
Taking the infimum proves
\begin{equation}\label{ch13:equation:growth_index_final_value}
\alpha^*(u)=\inf[m,\infty)=m .
\end{equation}
\end{proof}
\begin{remark}
For this smooth example, $|du|(x)=1$ at every point; consequently, this yields:
\[
\{x\in\mathbb R^m:|du|(x)=+\infty\}=\varnothing .
\]
The computable growth index $\alpha^*(u)=m$ must therefore not be confused with a pointwise infinite-value set.
\end{remark}

\begin{proposition}\label{ch13:theorem:minkowski_cap_critical_t}
Let $u$ satisfy the hypotheses of either Theorem~\ref{ch13:theorem:isolated_sing_tangent_unique} or Theorem~\ref{ch13:theorem:stress_flux_dini_blowdown}. For $\lambda>0$, define $u_\lambda(x)=u(\lambda x)$ and denote its normalized energy and spherical traces by $H_\lambda$ and $f^\lambda_r$. The base radius is $r_0/\lambda$, and the radial interval is $(0,r_0/\lambda)$ at the isolated end and $(r_0/\lambda,\infty)$ at infinity. On this interval, the following holds:
\[
H_\lambda(r)=H(\lambda r),
\qquad
f^\lambda_r=f_{\lambda r}.
\]
Moreover, the isolated-end and infinite-end Dini integrals are invariant under this rescaling, the two trace families have the same full $L^2$ limit whenever it exists, and their quantitative error tails transform only by $r\mapsto\lambda r$.
\end{proposition}
\begin{proof}
We begin with the differential of the rescaled map:
\begin{equation}\label{ch13:equation:dini_scaling_differential}
du_\lambda(x)=\lambda\,du(\lambda x),
\qquad
|du_\lambda(x)|^2=\lambda^2|du(\lambda x)|^2 .
\end{equation}
The change of variables $y=\lambda x$ has Jacobian $\lambda^{-m}$. At the isolated end, use $\mathcal I_r=B_r$; at infinity, use $\mathcal I_r=B_r\setminus\overline B_{r_0/\lambda}$. In either case, the radial base for $u_\lambda$ is $r_0/\lambda$, and
\begin{equation}\label{ch13:equation:dini_scaling_energy_change}
\begin{aligned}
E_\lambda(r)
&=\int_{\mathcal I_r}|du_\lambda(x)|^2dx\\
&=\lambda^{2-m}\int_{\lambda\mathcal I_r}|du(y)|^2dy
=\lambda^{2-m}E(\lambda r),
\end{aligned}
\end{equation}
where $\lambda\mathcal I_r=B_{\lambda r}$ at the isolated end and $\lambda\mathcal I_r=B_{\lambda r}\setminus\overline B_{r_0}$ at infinity.
At the isolated end, multiplication by $r^{2-m}$ immediately yields $H_\lambda(r)=H(\lambda r)$. At infinity, the boundary quantities must be transformed as well. Since $du_\lambda=\lambda du(\lambda x)$ and $dS_x=\lambda^{1-m}dS_y$ under $y=\lambda x$, one has:
\begin{equation}\label{ch13:equation:dini_scaling_boundary_quantities}
P_\lambda(s)=\lambda^{3-m}P(\lambda s),
\qquad
B_\lambda(s)=\lambda^{3-m}B(\lambda s).
\end{equation}
The rescaled base radius is $r_0/\lambda$. Because the original stress constant is defined by a one-sided limit, the same limit must be retained after rescaling rather than evaluating the fluxes at the potentially nonsmooth inner boundary. Thus
\begin{equation}\label{ch13:equation:dini_scaling_stress_constant}
\begin{aligned}
\mathfrak c_{r_0/\lambda}
&=\lim_{s\downarrow r_0/\lambda}
\bigl(2sP_\lambda(s)-sB_\lambda(s)\bigr)\\
&=\lambda^{2-m}\lim_{s\downarrow r_0/\lambda}
\bigl(2\lambda sP(\lambda s)-\lambda sB(\lambda s)\bigr)\\
&=\lambda^{2-m}\lim_{t\downarrow r_0}
\bigl(2tP(t)-tB(t)\bigr)
=\lambda^{2-m}\mathfrak c_{r_0}.
\end{aligned}
\end{equation}
For $m>2$, equations \eqref{ch13:equation:dini_scaling_energy_change} and \eqref{ch13:equation:dini_scaling_stress_constant} therefore give
\begin{equation}\label{ch13:equation:dini_scaling_H}
\begin{aligned}
H_\lambda(r)
&=r^{2-m}\left(E_\lambda(r)-\frac{\mathfrak c_{r_0/\lambda}}{m-2}\right)\\
&=r^{2-m}\lambda^{2-m}
\left(E(\lambda r)-\frac{\mathfrak c_{r_0}}{m-2}\right)
=H(\lambda r).
\end{aligned}
\end{equation}
For $m=2$, one has $\mathfrak c_{r_0/\lambda}=\mathfrak c_{r_0}$ and $\log(r/(r_0/\lambda))=\log(\lambda r/r_0)$; consequently, this yields:
\begin{equation}\label{ch13:equation:dini_scaling_H_m2}
H_\lambda(r)
=E(\lambda r)+\mathfrak c_{r_0}\log\frac{\lambda r}{r_0}
=H(\lambda r).
\end{equation}
Thus the same identity holds at the isolated end and at infinity.
Differentiation of this identity yields
\begin{equation}\label{ch13:equation:dini_scaling_H_prime}
H_\lambda'(r)=\lambda H'(\lambda r)
\qquad\text{for almost every }r.
\end{equation}
The quotient entering the Dini integral transforms with a pure scale factor:
\begin{equation}\label{ch13:equation:dini_scaling_integrand}
\frac{H_\lambda'(r)}r
=\frac{\lambda H'(\lambda r)}r
=\lambda^2\frac{H'(\lambda r)}{\lambda r}.
\end{equation}
At the isolated end, put $s=\lambda r$. Equation~\eqref{ch13:equation:dini_scaling_integrand} and $dr=\lambda^{-1}ds$ give
\begin{equation}\label{ch13:equation:dini_scaling_isolated_integral}
\begin{aligned}
\int_0^{r_0/\lambda}\left(\frac{H_\lambda'(r)}r\right)^{1/2}dr
&=\int_0^{r_0/\lambda}
\left(\frac{H'(\lambda r)}{\lambda r}\right)^{1/2}\lambda\,dr\\
&=\int_0^{r_0}\left(\frac{H'(s)}s\right)^{1/2}ds .
\end{aligned}
\end{equation}
At infinity, the same substitution on $[r_0/\lambda,\infty)$ yields
\begin{equation}\label{ch13:equation:dini_scaling_infinity_integral}
\begin{aligned}
\int_{r_0/\lambda}^{\infty}\left(\frac{H_\lambda'(r)}r\right)^{1/2}dr
&=\int_{r_0/\lambda}^{\infty}
\left(\frac{H'(\lambda r)}{\lambda r}\right)^{1/2}\lambda\,dr\\
&=\int_{r_0}^{\infty}\left(\frac{H'(s)}s\right)^{1/2}ds .
\end{aligned}
\end{equation}
Thus, after the base radius is rescaled to $r_0/\lambda$, the complete improper integral is unchanged at either endpoint.

For the traces, direct substitution in the definition yields
\begin{equation}\label{ch13:equation:dini_scaling_trace_values}
f^\lambda_r(\sigma)=u_\lambda(r\sigma)=u(\lambda r\sigma)
=f_{\lambda r}(\sigma)
\qquad(\sigma\in\mathbb S^{m-1}).
\end{equation}
Since this is an equality of functions, not merely a pointwise almost-everywhere relation, the following holds:
\begin{equation}\label{ch13:equation:dini_scaling_trace_norms}
\|f^\lambda_r-f^\lambda_s\|_2
=\|f_{\lambda r}-f_{\lambda s}\|_2 .
\end{equation}
If the original traces converge to $f_0$ at the isolated end, then
\begin{equation}\label{ch13:equation:dini_scaling_isolated_limit}
\lim_{r\downarrow0}\|f^\lambda_r-f_0\|_2
=\lim_{r\downarrow0}\|f_{\lambda r}-f_0\|_2=0 .
\end{equation}
Likewise, if the original exterior traces converge to $f_\infty$, then
\begin{equation}\label{ch13:equation:dini_scaling_infinity_limit}
\lim_{r\to\infty}\|f^\lambda_r-f_\infty\|_2
=\lim_{r\to\infty}\|f_{\lambda r}-f_\infty\|_2=0 .
\end{equation}
Uniqueness of the $L^2$ limit identifies the rescaled limits with $f_0$ and $f_\infty$, respectively.

Finally, the error bounds can be recomputed directly from the scaled Dini integrand. At the isolated end, applying the main estimate to $u_\lambda$ and substituting $s=\lambda\rho$ give
\begin{equation}\label{ch13:equation:dini_scaling_isolated_error}
\begin{aligned}
\|f^\lambda_r-f_0\|_2
&\le\frac1{\sqrt2}\int_0^r
\left(\frac{H_\lambda'(\rho)}\rho\right)^{1/2}d\rho\\
&=\frac1{\sqrt2}\int_0^r
\left(\frac{H'(\lambda\rho)}{\lambda\rho}\right)^{1/2}\lambda\,d\rho\\
&=\frac1{\sqrt2}\int_0^{\lambda r}
\left(\frac{H'(s)}s\right)^{1/2}ds .
\end{aligned}
\end{equation}
At infinity, the same computation on $[r,\infty)$ yields
\begin{equation}\label{ch13:equation:dini_scaling_infinity_error}
\begin{aligned}
\|f^\lambda_r-f_\infty\|_2
&\le\frac1{\sqrt2}\int_r^\infty
\left(\frac{H_\lambda'(\rho)}\rho\right)^{1/2}d\rho\\
&=\frac1{\sqrt2}\int_r^\infty
\left(\frac{H'(\lambda\rho)}{\lambda\rho}\right)^{1/2}\lambda\,d\rho\\
&=\frac1{\sqrt2}\int_{\lambda r}^{\infty}
\left(\frac{H'(s)}s\right)^{1/2}ds .
\end{aligned}
\end{equation}
These formulas agree with inserting \eqref{ch13:equation:dini_scaling_trace_values} into the original error estimates. Hence rescaling preserves finiteness of the criterion, the limiting spherical trace, and the exact radial tail transformation.
\end{proof}

\begin{theorem}\label{ch13:theorem:cone_uniform_energy_lower}
Let $\Sigma$ be a closed $(m-1)$-dimensional Riemannian manifold, let $\varphi_0\in W^{1,2}(\Sigma;\mathbb R^Q)$, and define $\varphi(x)=\varphi_0(x/|x|)$ on the $m$-dimensional cone with link $\Sigma$. Write $c_\Sigma=\int_\Sigma|d_\Sigma\varphi_0|^2d\sigma$. If $m>2$, then
\[
E(R):=\int_{B_R}|d\varphi|^2dx
=\frac{R^{m-2}}{m-2}c_\Sigma .
\]
Consequently, $R^{2-m}E(R)=c_\Sigma/(m-2)$ is constant, and $E(R)$ is identically zero exactly when $\varphi_0$ is locally constant almost everywhere on $\Sigma$; it is globally constant almost everywhere when $\Sigma$ is connected. In the borderline dimension $m=2$, for every $0<\rho<R$, one has:
\[
\int_{B_R\setminus B_\rho}|d\varphi|^2dx
=c_\Sigma\log\frac R\rho .
\]
\end{theorem}
\begin{proof}
Zero homogeneity yields the pointwise identity
\[
|d\varphi(r\sigma)|^2=r^{-2}|d_\Sigma\varphi_0(\sigma)|^2,
\qquad dx=r^{m-1}dr\,d\sigma .
\]
Thus, for every $0<\rho<R$ and every $m\ge2$, Tonelli's theorem yields the exact annular formula
\[
\begin{aligned}
\int_{B_R\setminus B_\rho}|d\varphi|^2dx
&=\int_\rho^R\int_\Sigma
r^{m-3}|d_\Sigma\varphi_0(\sigma)|^2d\sigma\,dr\\
&=c_\Sigma\int_\rho^Rr^{m-3}dr .
\end{aligned}
\]
If $m>2$, the radial factor is
\[
\int_\rho^Rr^{m-3}dr
=\frac{R^{m-2}-\rho^{m-2}}{m-2}.
\]
Letting $\rho\downarrow0$ is justified by monotone convergence and yields
\[
E(R)=\frac{c_\Sigma}{m-2}R^{m-2},
\qquad
R^{2-m}E(R)=\frac{c_\Sigma}{m-2}.
\]
If $m=2$, the radial integral instead equals
\begin{equation}
\int_\rho^Rr^{-1}dr=\log R-\log\rho=\log\frac R\rho,
\end{equation}
which proves the borderline annular formula. Moreover, when $c_\Sigma>0$, the following holds:
\begin{equation}
\lim_{\rho\downarrow0}\int_{B_R\setminus B_\rho}|d\varphi|^2dx
=c_\Sigma\lim_{\rho\downarrow0}\log\frac R\rho=+\infty .
\end{equation}
Finally, for $m>2$ and any fixed $R>0$, the exact formula yields the equivalence
\begin{equation}
E(R)=0
\quad\Longleftrightarrow\quad
\frac{R^{m-2}}{m-2}c_\Sigma=0
\quad\Longleftrightarrow\quad c_\Sigma=0 .
\end{equation}
Since $|d_\Sigma\varphi_0|^2$ is nonnegative and measurable, one has:
\begin{equation}\label{ch13:equation:cone_uniform_zero_angular_energy}
c_\Sigma=0
\quad\Longleftrightarrow\quad
d_\Sigma\varphi_0=0\ \text{almost everywhere on }\Sigma .
\end{equation}
Thus $\varphi_0$ is constant almost everywhere on each connected component of $\Sigma$, and globally constant almost everywhere if $\Sigma$ is connected.
\end{proof}
\begin{remark}
The $m>2$ formula cannot be extended by substituting $m=2$: positive angular energy produces logarithmic divergence at the vertex in dimension two. Likewise, a universal positive lower bound for normalized cone energy must exclude $c_\Sigma=0$ by a nonflat boundary or nonvanishing angular-energy condition.
\end{remark}

\section{Compactness and Common Blow-Down Traces}\label{ch13:section:compact_sphere_dini_blowdown}

In this section, we separate bounded-energy compactness from the Dini path estimate. A final proposition identifies the zero-homogeneous limit by its spherical trace.

\begin{lemma}\label{ch13:lemma:compact_sphere_radial_collapse}
Let $u$ satisfy the geometric hypotheses of Theorem~\ref{ch13:theorem:compact_sphere_dini_blowdown_existence}, and assume only that $H$ is bounded above. Put $A=B_2\setminus\overline B_{1/2}$ and $u_R(x)=u(Rx)$. For every sequence $R_j\to\infty$, there are a subsequence $R_{j_k}$ and a map $\varphi\in W^{1,2}(A;\mathbb R^{\ell+1})$ such that $\varphi(x)\in N$ for almost every $x\in A$, $\varphi$ is zero-homogeneous, and
\[
u_{R_{j_k}}\rightharpoonup\varphi\quad\text{weakly in }W^{1,2}(A;\mathbb R^{\ell+1}),
\qquad
u_{R_{j_k}}\to\varphi\quad\text{strongly in }L^2(A;\mathbb R^{\ell+1}).
\]
Moreover, the radial derivatives converge to zero strongly in $L^2(A)$. The limit $H_\infty=\lim_{r\to\infty}H(r)$ exists, and the full annular energies satisfy
\[
\lim_{R\to\infty}\int_A|du_R|^2dx
=
\begin{cases}
(2^{m-2}-2^{2-m})H_\infty,&m>2,\\[4pt]
-\mathfrak c_{R_0}\log4,&m=2.
\end{cases}
\]
\end{lemma}
\begin{proof}
The exterior stress formula proved in Theorem~\ref{ch13:theorem:stress_flux_dini_blowdown} yields $H'=2r^{2-m}P\ge0$. Thus $H$ is nondecreasing. It is bounded above by hypothesis and bounded below by its finite value at the inner endpoint; consequently, this yields:
\begin{equation}\label{ch13:equation:compact_blowdown_H_limit}
\Lambda_H:=\sup_{r>R_0}|H(r)|
\le |H(R_0)|+|\Lambda|<+\infty,
\qquad
H(r)\longrightarrow H_\infty\in\mathbb R .
\end{equation}
For every sufficiently large $R$, $u_R$ is smooth on $A$. Its Dirichlet energy is
\begin{equation}\label{ch13:equation:compact_blowdown_full_energy_raw}
\int_A|du_R|^2dx
=R^{2-m}\bigl(E_\infty(2R)-E_\infty(R/2)\bigr).
\end{equation}
If $m>2$, then $E_\infty(r)=r^{m-2}H(r)+\mathfrak c_{R_0}/(m-2)$, and hence
\begin{equation}\label{ch13:equation:compact_blowdown_full_energy_mgt2}
\int_A|du_R|^2dx
=2^{m-2}H(2R)-2^{2-m}H(R/2)
\le(2^{m-2}+2^{2-m})\Lambda_H .
\end{equation}
If $m=2$, then $E_\infty(r)=H(r)-\mathfrak c_{R_0}\log(r/R_0)$, and therefore
\begin{equation}\label{ch13:equation:compact_blowdown_full_energy_m2}
\int_A|du_R|^2dx
=H(2R)-H(R/2)-\mathfrak c_{R_0}\log4
\le2\Lambda_H+|\mathfrak c_{R_0}|\log4 .
\end{equation}
Taking the two limits $H(2R)\to H_\infty$ and $H(R/2)\to H_\infty$ separately yields
\begin{equation}\label{ch13:equation:compact_blowdown_energy_limit_mgt2}
\int_A|du_R|^2dx
=2^{m-2}H(2R)-2^{2-m}H(R/2)
\longrightarrow(2^{m-2}-2^{2-m})H_\infty
\qquad(m>2).
\end{equation}
In dimension two, the same two H terms cancel in the limit, while the fixed boundary correction remains:
\begin{equation}\label{ch13:equation:compact_blowdown_energy_limit_m2}
\int_A|du_R|^2dx
=H(2R)-H(R/2)-\mathfrak c_{R_0}\log4
\longrightarrow-\mathfrak c_{R_0}\log4
\qquad(m=2).
\end{equation}
This proves the energy-limit assertion in the lemma.

The target is the unit sphere; consequently, $|u_R|=1$ almost everywhere. The explicit annular bounds above therefore give a constant $C_A$, depending only on $m$, $\Lambda_H$, and, when $m=2$, $\mathfrak c_{R_0}$, such that
\begin{equation}\label{ch13:equation:compact_blowdown_uniform_W12_bound}
\sup_{R\ \text{large}}\left(\int_A|u_R|^2dx+\int_A|du_R|^2dx\right)
\le |A|+C_A<+\infty .
\end{equation}
The Hilbert-space Banach--Alaoglu theorem therefore supplies a subsequence converging weakly in $W^{1,2}(A;\mathbb R^{\ell+1})$. This uses only the explicit bound \eqref{ch13:equation:compact_blowdown_uniform_W12_bound}; no strong compactness theorem for stationary harmonic maps is hidden in the extraction. The weak-convergence convention is the one used for stationary maps in Definition~2.5 of Naber--Valtorta \cite[Definition~2.5]{ch10:NV2017}. Lin--Rivi\`ere begin their sphere-valued energy-defect analysis with bounded-energy subsequences \cite[Introduction]{ch12:LinRiviere2002}; the present argument instead retains only their weak ambient limit and proves radial collapse directly from $H'$. On the fixed smooth annulus, the Rellich--Kondrachov theorem yields strong $L^2$ convergence after another extraction. Thus
\begin{equation}\label{ch13:equation:compact_blowdown_weak_strong_limit}
u_{R_{j_k}}\rightharpoonup\varphi\quad\text{in }W^{1,2}(A;\mathbb R^{\ell+1}),
\qquad
u_{R_{j_k}}\to\varphi\quad\text{in }L^2(A;\mathbb R^{\ell+1}).
\end{equation}
A further subsequence converges almost everywhere. Since $|u_{R_{j_k}}|=1$ and $N=\mathbb S^\ell$ is closed, one has:
\begin{equation}\label{ch13:equation:compact_blowdown_limit_target}
|\varphi(x)|=1,
\qquad \varphi(x)\in N
\qquad\text{for almost every }x\in A .
\end{equation}
The almost-everywhere subsequence is used only to identify the target values; the weak and strong convergence statements remain valid for the preceding subsequence because their limits are unchanged.

The stronger radial statement uses monotonicity rather than only bounded energy. Since $P(s)=\frac12s^{m-2}H'(s)$, the following holds:
\begin{equation}\label{ch13:equation:compact_blowdown_radial_energy_exact}
\begin{aligned}
\int_A|\partial_ru_R|^2dx
&=R^{2-m}\int_{R/2}^{2R}P(s)ds\\
&=\frac12R^{2-m}\int_{R/2}^{2R}s^{m-2}H'(s)ds .
\end{aligned}
\end{equation}
For $m\ge2$ and $s\le2R$, one has $s^{m-2}\le(2R)^{m-2}$. Therefore
\begin{equation}\label{ch13:equation:compact_blowdown_radial_energy_bound}
0\le\int_A|\partial_ru_R|^2dx
\le2^{m-3}\bigl(H(2R)-H(R/2)\bigr)
\longrightarrow0
\end{equation}
by \eqref{ch13:equation:compact_blowdown_H_limit}. This proves strong radial collapse for the whole sequence, and hence for the selected subsequence.

For every $\xi\in C_c^\infty(A;\mathbb R^{\ell+1})$, weak convergence of the full gradient and Cauchy--Schwarz give
\begin{equation}\label{ch13:equation:compact_blowdown_radial_distribution}
\left|\int_A\langle\partial_r\varphi,\xi\rangle dx\right|
=\lim_{k\to\infty}\left|\int_A\langle\partial_ru_{R_{j_k}},\xi\rangle dx\right|
\le\|\xi\|_2\lim_{k\to\infty}\|\partial_ru_{R_{j_k}}\|_2=0 .
\end{equation}
Thus $\partial_r\varphi=0$ almost everywhere. To turn this radial derivative identity into a precise zero-homogeneity statement, let $\eta\in C_c^\infty((1/2,2))$ and $\psi\in C^\infty(\mathbb S^{m-1})$, and define
\begin{equation}\label{ch13:equation:compact_blowdown_polar_test}
\xi_{\eta,\psi}(r\sigma)=r^{1-m}\eta(r)\psi(\sigma),
\qquad \tfrac12<r<2 .
\end{equation}
Since $\xi_{\eta,\psi}\in C_c^\infty(A)$ and the divergence of its radial vector field satisfies
\begin{equation}\label{ch13:equation:compact_blowdown_polar_divergence}
\operatorname{div}(\xi_{\eta,\psi}e_r)
=r^{1-m}\partial_r\bigl(r^{m-1}\xi_{\eta,\psi}\bigr)
=\eta'(r)\psi(\sigma),
\end{equation}
integration by parts and $\partial_r\varphi=e_r\cdot\nabla\varphi=0$ yield
\begin{equation}\label{ch13:equation:compact_blowdown_polar_weak_equation}
\begin{aligned}
0&=-\int_A\langle\nabla\varphi,e_r\rangle\xi_{\eta,\psi}\,dx
=\int_A\langle\varphi,\operatorname{div}(\xi_{\eta,\psi}e_r)\rangle dx\\
&=\int_{\mathbb S^{m-1}}\int_{1/2}^2
\langle\varphi(r\sigma),\eta'(r)\psi(\sigma)\rangle dr\,d\sigma .
\end{aligned}
\end{equation}
Fix $\eta_0\in C_c^\infty((1/2,2))$ with $\int_{1/2}^2\eta_0(r)dr=1$, and define an $L^2$ spherical trace by
\begin{equation}\label{ch13:equation:compact_blowdown_candidate_trace}
f(\sigma):=\int_{1/2}^2\varphi(r\sigma)\eta_0(r)dr .
\end{equation}
For any $\eta\in C_c^\infty((1/2,2))$, put $c_\eta=\int_{1/2}^2\eta(r)dr$ and
\begin{equation}\label{ch13:equation:compact_blowdown_primitive_test}
\zeta_\eta(r)=\int_{1/2}^r\bigl(\eta(s)-c_\eta\eta_0(s)\bigr)ds .
\end{equation}
The primitive $\zeta_\eta$ belongs to $C_c^\infty((1/2,2))$, because its boundary values vanish and its total integrand has integral zero. Substituting $\zeta_\eta$ for $\eta$ in \eqref{ch13:equation:compact_blowdown_polar_weak_equation} yields, for every $\psi$, the following:
\begin{equation}\label{ch13:equation:compact_blowdown_eta_recovery}
\int_{\mathbb S^{m-1}}\int_{1/2}^2
\langle\varphi(r\sigma)-f(\sigma),\eta(r)\psi(\sigma)\rangle dr\,d\sigma=0 .
\end{equation}
Products $\eta(r)\psi(\sigma)$, together with a smooth partition of unity on $\mathbb S^{m-1}$, span a space dense in $L^2(A)$ after inclusion of the nonvanishing polar Jacobian. Therefore
\begin{equation}\label{ch13:equation:compact_blowdown_zero_homogeneity_final}
\varphi(r\sigma)=f(\sigma)
\qquad\text{for almost every }(r,\sigma)\in(1/2,2)\times\mathbb S^{m-1},
\end{equation}
which is exactly zero homogeneity almost everywhere on $A$.
\end{proof}

\begin{lemma}\label{ch13:lemma:compact_sphere_dini_path}
Under the full hypotheses of Theorem~\ref{ch13:theorem:compact_sphere_dini_blowdown_existence}, there is a unique $f_\infty\in L^2(\mathbb S^{m-1};N)$ such that
\[
f_R\to f_\infty\quad\text{in }L^2,
\qquad
\|f_R-f_\infty\|_2
\le\frac1{\sqrt2}\int_R^\infty\sqrt{H'(r)/r}\,dr .
\]
\end{lemma}
\begin{proof}
The stationary monotonicity formula \cite[Equation~(1.6)]{ch12:Lin1999} and the exterior boundary correction give $H'(r)=2r^{2-m}P(r)$. Define the unit-sphere radial norm
\begin{equation}\label{ch13:equation:compact_path_A_definition}
\mathcal A(r):=\int_{\mathbb S^{m-1}}|\partial_ru(r\sigma)|^2d\sigma .
\end{equation}
Since $P(r)=r^{m-1}\mathcal A(r)$, the following holds:
\begin{equation}\label{ch13:equation:compact_path_A_Hprime}
\mathcal A(r)=r^{1-m}P(r)=\frac{H'(r)}{2r}.
\end{equation}
For $R_0<s<R<\infty$, uniform continuity of $u$ and $\partial_ru$ on the closed annulus $\{s\le|x|\le R\}$ makes $r\mapsto f_r$ continuously differentiable with values in $L^2(\mathbb S^{m-1};\mathbb R^{\ell+1})$. In particular, the Banach-valued Newton--Leibniz identity is
\begin{equation}\label{ch13:equation:compact_path_banach_newton_leibniz}
f_R-f_s=\int_s^R\partial_rf_r\,dr
\qquad\text{in }L^2(\mathbb S^{m-1};\mathbb R^{\ell+1}).
\end{equation}
The same identity can be verified directly by pairing with any $\xi\in L^2$:
\begin{equation}\label{ch13:equation:compact_path_pairing_fubini}
\begin{aligned}
\langle f_R-f_s,\xi\rangle
&=\int_{\mathbb S^{m-1}}\int_s^R
\langle\partial_ru(r\sigma),\xi(\sigma)\rangle dr\,d\sigma\\
&=\int_s^R\langle\partial_rf_r,\xi\rangle dr
=\left\langle\int_s^R\partial_rf_r\,dr,\xi\right\rangle .
\end{aligned}
\end{equation}
Fubini's theorem applies because the derivative is bounded on the compact annulus and $\|\xi\|_{L^1}\le|\mathbb S^{m-1}|^{1/2}\|\xi\|_{L^2}$. Minkowski's integral inequality therefore yields
\begin{equation}\label{ch13:equation:compact_path_cauchy_raw}
\|f_R-f_s\|_2
\le\int_s^R\|\partial_rf_r\|_2dr
=\int_s^R\mathcal A(r)^{1/2}dr
=\frac1{\sqrt2}\int_s^R\sqrt{\frac{H'(r)}r}\,dr .
\end{equation}
Finiteness of the Dini integral makes the right-hand side a Cauchy tail. Thus $f_R$ has a limit $f_\infty$ in the complete Hilbert space $L^2(\mathbb S^{m-1};\mathbb R^{\ell+1})$. Fixing $s$ and letting $R\to\infty$ in \eqref{ch13:equation:compact_path_cauchy_raw} give
\begin{equation}\label{ch13:equation:compact_path_error}
\|f_s-f_\infty\|_2
\le\frac1{\sqrt2}\int_s^\infty\sqrt{\frac{H'(r)}r}\,dr .
\end{equation}
Strong $L^2$ convergence yields almost-everywhere convergence along a subsequence of every sequence $R_j\to\infty$. Since $f_R(\sigma)=u(R\sigma)\in N$ and $N=\mathbb S^\ell$ is closed, $f_\infty(\sigma)\in N$ almost everywhere. Uniqueness follows from uniqueness of limits in a metric space.
\end{proof}

\begin{theorem}\label{ch13:proposition:compact_sphere_trace_identification}
Suppose $R_j\to\infty$, $u_{R_j}\rightharpoonup\varphi$ weakly in $W^{1,2}(A;\mathbb R^{\ell+1})$, $\varphi$ takes values in $N$ almost everywhere and is zero-homogeneous, and $f_{R_j}\to f_\infty$ strongly in $L^2(\mathbb S^{m-1};N)$. Then
\[
\varphi(x)=f_\infty(x/|x|)
\qquad\text{for almost every }x\in A .
\]
\end{theorem}
\begin{proof}
Put $A_{\mathrm{tr}}:=B_{3/2}\setminus\overline B_1\Subset A$. The unit sphere is one component of $\partial A_{\mathrm{tr}}$, although it lies in the interior of the original annulus $A$. Restriction to $A_{\mathrm{tr}}$ followed by the bounded trace operator $\operatorname{tr}:W^{1,2}(A_{\mathrm{tr}})\to L^2(\partial A_{\mathrm{tr}})$ therefore defines a bounded linear interior-sphere trace on $W^{1,2}(A)$. For every $\xi\in L^2(\mathbb S^{m-1};\mathbb R^{\ell+1})$, the functional
\begin{equation}\label{ch13:equation:compact_trace_functional}
\Lambda_\xi(v):=\int_{\mathbb S^{m-1}}\langle\operatorname{tr}v,\xi\rangle d\sigma
\end{equation}
is bounded on $W^{1,2}(A)$. Weak convergence therefore yields $\Lambda_\xi(u_{R_j})\to\Lambda_\xi(\varphi)$. On the other hand, $\operatorname{tr}u_{R_j}=f_{R_j}$ and $f_{R_j}\to f_\infty$ strongly in $L^2$; consequently, this yields:
\begin{equation}\label{ch13:equation:compact_trace_pairing_limit}
\int_{\mathbb S^{m-1}}\langle f_\infty-\operatorname{tr}\varphi,\xi\rangle d\sigma=0
\qquad\text{for every }\xi .
\end{equation}
Choosing $\xi=f_\infty-\operatorname{tr}\varphi$ proves
\begin{equation}\label{ch13:equation:compact_trace_identification}
\operatorname{tr}\varphi=f_\infty
\qquad\text{almost everywhere on }\mathbb S^{m-1}.
\end{equation}
Zero homogeneity yields $\varphi(r\sigma)=\varphi(\sigma)$ for almost every $(r,\sigma)$. Fubini's theorem provides a full-measure angular set on which both this radial identity and \eqref{ch13:equation:compact_trace_identification} hold. Consequently,
\begin{equation}\label{ch13:equation:compact_zero_homogeneous_recovery}
\varphi(r\sigma)=f_\infty(\sigma)
\qquad\text{for almost every }(r,\sigma).
\end{equation}
The polar volume factor $r^{m-1}$ is positive and bounded on $A$; consequently, this is exactly $\varphi(x)=f_\infty(x/|x|)$ for almost every $x\in A$.
\end{proof}

\begin{proof}[Proof of Theorem~\ref{ch13:theorem:compact_sphere_dini_blowdown_existence}]
The Dini path calculation in Lemma~\ref{ch13:lemma:compact_sphere_dini_path} begins with
\begin{equation}\label{ch13:equation:compact_main_A_Hprime}
\mathcal A(r):=\int_{\mathbb S^{m-1}}|\partial_ru(r\sigma)|^2d\sigma
=r^{1-m}P(r)=\frac{H'(r)}{2r}.
\end{equation}
For $R_0<s<R$, this yields the quantitative path estimate
\begin{equation}\label{ch13:equation:compact_main_path_estimate}
\|f_R-f_s\|_2
\le\int_s^R\mathcal A(r)^{1/2}dr
=\frac1{\sqrt2}\int_s^R\sqrt{\frac{H'(r)}r}\,dr .
\end{equation}
By the Dini hypothesis, the tail satisfies
\begin{equation}\label{ch13:equation:compact_main_dini_tail}
\lim_{s\to\infty}\sup_{R>s}\|f_R-f_s\|_2
\le\frac1{\sqrt2}\lim_{s\to\infty}\int_s^\infty\sqrt{\frac{H'(r)}r}\,dr=0 .
\end{equation}
We therefore infer that $f_R$ is Cauchy in the complete Hilbert space $L^2(\mathbb S^{m-1};\mathbb R^{\ell+1})$. After fixing $s$ and letting $R\to\infty$, its limit $f_\infty$ satisfies:
\begin{equation}\label{ch13:equation:compact_main_error_bound}
\|f_s-f_\infty\|_2
\le\frac1{\sqrt2}\int_s^\infty\sqrt{\frac{H'(r)}r}\,dr .
\end{equation}
Almost-everywhere convergence along a subsequence of every sequence of radii and $|f_R|=1$ imply
\begin{equation}\label{ch13:equation:compact_main_trace_target}
|f_\infty(\sigma)|=1,
\qquad f_\infty(\sigma)\in N
\qquad\text{for almost every }\sigma .
\end{equation}
Uniqueness in the Hilbert space makes this $f_\infty$ independent of every auxiliary extraction.

We now turn to an arbitrary sequence $R_j\to\infty$. The boundedness and monotonicity conclusions in Lemma~\ref{ch13:lemma:compact_sphere_radial_collapse} give
\begin{equation}\label{ch13:equation:compact_main_H_limit}
H(r)\nearrow H_\infty\in\mathbb R,
\qquad \Lambda_H:=\sup_{r>R_0}|H(r)|<+\infty .
\end{equation}
The annular energy formulas \eqref{ch13:equation:compact_blowdown_full_energy_mgt2}--\eqref{ch13:equation:compact_blowdown_full_energy_m2} therefore provide a uniform bound
\begin{equation}\label{ch13:equation:compact_main_W12_boundedness}
\sup_j\left(\|u_{R_j}\|_{L^2(A)}^2+\|du_{R_j}\|_{L^2(A)}^2\right)<+\infty .
\end{equation}
After extraction, the weak and Rellich limits supplied by that lemma satisfy
\begin{equation}\label{ch13:equation:compact_main_compactness_conclusion}
u_{R_{j_k}}\rightharpoonup\varphi\quad\text{weakly in }W^{1,2}(A;\mathbb R^{\ell+1}),
\qquad
u_{R_{j_k}}\to\varphi\quad\text{strongly in }L^2(A;\mathbb R^{\ell+1}),
\end{equation}
with $\varphi(x)\in N$ almost everywhere. In addition, the exact radial calculation yields
\begin{equation}\label{ch13:equation:compact_main_radial_collapse}
\int_A|\partial_ru_{R_{j_k}}|^2dx
\le2^{m-3}\bigl(H(2R_{j_k})-H(R_{j_k}/2)\bigr)
\longrightarrow0 .
\end{equation}
Weak convergence of the full gradient then yields $\partial_r\varphi=0$. The polar test-function calculation in Lemma~\ref{ch13:lemma:compact_sphere_radial_collapse} converts this into the precise identity
\begin{equation}\label{ch13:equation:compact_main_zero_homogeneous}
\varphi(r\sigma)=f(\sigma)
\qquad\text{for almost every }(r,\sigma)\in(1/2,2)\times\mathbb S^{m-1},
\end{equation}
for some $f\in L^2(\mathbb S^{m-1};\mathbb R^{\ell+1})$; in particular, $\varphi$ is zero-homogeneous.

Finally, we identify $f$ with the previously fixed $f_\infty$. The two trace inputs for the selected subsequence are
\begin{equation}\label{ch13:equation:compact_main_selected_trace_inputs}
f_{R_{j_k}}\longrightarrow f_\infty,
\qquad \operatorname{tr}u_{R_{j_k}}=f_{R_{j_k}} .
\end{equation}
The trace functional $\Lambda_\xi$ in Theorem~\ref{ch13:proposition:compact_sphere_trace_identification} is continuous on $W^{1,2}$; consequently, weak convergence yields
\begin{equation}\label{ch13:equation:compact_main_trace_weak_limit}
\Lambda_\xi(u_{R_{j_k}})\longrightarrow\Lambda_\xi(\varphi)
\qquad(\xi\in L^2(\mathbb S^{m-1};\mathbb R^{\ell+1})).
\end{equation}
On the other hand, $\operatorname{tr}u_{R_{j_k}}=f_{R_{j_k}}$ and the full trace limit imply
\begin{equation}\label{ch13:equation:compact_main_trace_strong_limit}
\Lambda_\xi(u_{R_{j_k}})
=\int_{\mathbb S^{m-1}}\langle f_{R_{j_k}},\xi\rangle d\sigma
\longrightarrow\int_{\mathbb S^{m-1}}\langle f_\infty,\xi\rangle d\sigma .
\end{equation}
Comparing the two limits and choosing $\xi=f_\infty-\operatorname{tr}\varphi$ give
\begin{equation}\label{ch13:equation:compact_main_trace_equality}
\int_{\mathbb S^{m-1}}|f_\infty-\operatorname{tr}\varphi|^2d\sigma=0,
\qquad \operatorname{tr}\varphi=f_\infty .
\end{equation}
Substituting this trace into \eqref{ch13:equation:compact_main_zero_homogeneous}, we infer
\begin{equation}\label{ch13:equation:compact_main_limit_identification}
\varphi(x)=f_\infty(x/|x|)=\Phi_\infty(x)
\qquad\text{for almost every }x\in A .
\end{equation}
Because $f_\infty$ was fixed by the entire trace family before choosing $R_{j_k}$, the same object $\Phi_\infty$ is obtained for every initial sequence and every admissible subsequence.
\end{proof}

\begin{proof}[Proof of Theorem~\ref{ch13:corollary:compact_sphere_full_family_convergence}]
Set $\mathcal X=W^{1,2}(A;\mathbb R^{\ell+1})$. We first prove weak convergence of the full family. If $u_R$ did not converge weakly to $\Phi_\infty$ as $R\to\infty$, a basic weak neighborhood of $\Phi_\infty$ would be visited infinitely often at arbitrarily large radii. Such a neighborhood is determined by finitely many dual functionals. Consequently, there would be $\Lambda^1,\ldots,\Lambda^N\in\mathcal X^*$, a number $\eta_0>0$, and radii $R_j\to\infty$ such that
\begin{equation}\label{ch13:equation:compact_full_family_weak_violation}
\max_{1\le n\le N}
\left|\Lambda^n(u_{R_j})-\Lambda^n(\Phi_\infty)\right|
\ge\eta_0
\qquad(j\in\mathbb N).
\end{equation}
Theorem~\ref{ch13:theorem:compact_sphere_dini_blowdown_existence}, applied to this particular sequence $R_j$, supplies a subsequence $R_{j_k}$ for which $u_{R_{j_k}}\rightharpoonup\Phi_\infty$ weakly in $\mathcal X$. Testing this weak convergence with the finitely many selected functionals yields
\begin{equation}\label{ch13:equation:compact_full_family_weak_selected_limit}
\max_{1\le n\le N}
\left|\Lambda^n(u_{R_{j_k}})-\Lambda^n(\Phi_\infty)\right|
\longrightarrow0
\qquad(k\to\infty).
\end{equation}
For sufficiently large $k$, the left-hand side is smaller than $\eta_0$, contradicting \eqref{ch13:equation:compact_full_family_weak_violation}. Hence no such weak neighborhood and sequence exist, and $u_R\rightharpoonup\Phi_\infty$ in $\mathcal X$ as $R\to\infty$.

For the strong $L^2$ statement, we compute the full annular error directly rather than extracting another subsequence. Write $x=s\sigma$ with $s\in(1/2,2)$ and $\sigma\in\mathbb S^{m-1}$. The identities $u_R(x)=u(Rs\sigma)=f_{Rs}(\sigma)$ and $\Phi_\infty(x)=f_\infty(\sigma)$ give the following polar-coordinate expression:
\begin{equation}\label{ch13:equation:compact_full_family_polar_error}
\|u_R-\Phi_\infty\|_{L^2(A)}^2
=\int_{1/2}^2s^{m-1}
\|f_{Rs}-f_\infty\|_{L^2(\mathbb S^{m-1})}^2ds .
\end{equation}
For $R>2R_0$, every $Rs>R_0$ on the integration interval. The quantitative trace error in Theorem~\ref{ch13:theorem:compact_sphere_dini_blowdown_existence} therefore yields
\begin{equation}\label{ch13:equation:compact_full_family_trace_pointwise_bound}
\|f_{Rs}-f_\infty\|_2^2
\le\frac12\left(\int_{Rs}^{\infty}\sqrt{\frac{H'(r)}r}\,dr\right)^2
\le\frac12\left(\int_{R/2}^{\infty}\sqrt{\frac{H'(r)}r}\,dr\right)^2 ,
\end{equation}
where the second inequality uses $Rs\ge R/2$ and monotonicity of the Dini tail. Substitution into \eqref{ch13:equation:compact_full_family_polar_error} yields
\begin{equation}\label{ch13:equation:compact_full_family_radial_integration}
\begin{aligned}
\|u_R-\Phi_\infty\|_{L^2(A)}^2
&\le\frac12\left(\int_{R/2}^{\infty}\sqrt{\frac{H'(r)}r}\,dr\right)^2
\int_{1/2}^2s^{m-1}ds\\
&=\frac{2^m-2^{-m}}{2m}
\left(\int_{R/2}^{\infty}\sqrt{\frac{H'(r)}r}\,dr\right)^2 .
\end{aligned}
\end{equation}
Here we used the exact elementary integral
\begin{equation}\label{ch13:equation:compact_full_family_radial_moment}
\int_{1/2}^2s^{m-1}ds
=\frac{2^m-2^{-m}}m .
\end{equation}
Finally, finiteness of the Dini integral yields
\begin{equation}\label{ch13:equation:compact_full_family_dini_tail_zero}
\int_{R/2}^{\infty}\sqrt{\frac{H'(r)}r}\,dr
\longrightarrow0\qquad(R\to\infty).
\end{equation}
Thus \eqref{ch13:equation:compact_full_family_radial_integration} proves both the displayed quantitative estimate and strong $L^2$ convergence of the full continuous family.

It remains to prove the angular Sobolev regularity and energy bound. Because $\Phi_\infty(r\sigma)=f_\infty(\sigma)$ is zero-homogeneous, polar differentiation yields
\begin{equation}\label{ch13:equation:compact_full_family_angular_derivative}
\partial_r\Phi_\infty=0,
\qquad
|d\Phi_\infty(r\sigma)|^2
=r^{-2}|d_{\mathbb S}f_\infty(\sigma)|^2 .
\end{equation}
Define
\begin{equation}\label{ch13:equation:compact_full_family_angular_radial_constant}
\mathscr C_m:=\int_{1/2}^2r^{m-3}dr
=
\begin{cases}
\dfrac{2^{m-2}-2^{2-m}}{m-2},&m>2,\\[6pt]
\log4,&m=2 .
\end{cases}
\end{equation}
Integrating \eqref{ch13:equation:compact_full_family_angular_derivative} over $A$ in polar coordinates therefore yields the exact identity
\begin{equation}\label{ch13:equation:compact_full_family_angular_energy_identity}
\int_A|d\Phi_\infty|^2dx
=\mathscr C_m\int_{\mathbb S^{m-1}}|d_{\mathbb S}f_\infty|^2d\sigma .
\end{equation}
Since $\Phi_\infty\in W^{1,2}(A)$ and $0<\mathscr C_m<\infty$, this identity shows that $f_\infty$ has a square-integrable spherical weak gradient; consequently, $f_\infty\in W^{1,2}(\mathbb S^{m-1})$.

Weak convergence $du_R\rightharpoonup d\Phi_\infty$ in $L^2(A)$ and lower semicontinuity of the $L^2$ norm give
\begin{equation}\label{ch13:equation:compact_full_family_energy_lower_semicontinuity}
\int_A|d\Phi_\infty|^2dx
\le\liminf_{R\to\infty}\int_A|du_R|^2dx .
\end{equation}
Lemma~\ref{ch13:lemma:compact_sphere_radial_collapse} proves that the right-hand energy limit exists and equals $(2^{m-2}-2^{2-m})H_\infty$ when $m>2$, respectively $-\mathfrak c_{R_0}\log4$ when $m=2$. Combining that limit with \eqref{ch13:equation:compact_full_family_angular_radial_constant}--\eqref{ch13:equation:compact_full_family_energy_lower_semicontinuity} yields
\begin{equation}\label{ch13:equation:compact_full_family_final_angular_energy_bound}
\int_{\mathbb S^{m-1}}|d_{\mathbb S}f_\infty|^2d\sigma
\le
\begin{cases}
(m-2)H_\infty,&m>2,\\[4pt]
-\mathfrak c_{R_0},&m=2 .
\end{cases}
\end{equation}
This completes the proof of the corollary.
\end{proof}

\begin{remark}\label{ch13:section:comparison_classical_theories}\label{ch13:subsection:framework_comparison}
The stress--energy identity yields exact radial information, whereas defect rectifiability, energy quantization, and dimension bounds require compactness and blow-up analysis. The product cutoff enters after its support has been computed, and its zero outer term is recorded explicitly.

The analytic mechanisms behind these theorems differ from the radial calculations here. Naber--Valtorta's quantitative energy identity separates tangential, transverse-radial, and angular energy contributions and treats them through logarithmic improvement, stationary-vector-field estimates, and angular superconvexity \cite[Sections~3--10]{ch13:NaberValtortaEnergy2026}. Their rectifiable-Reifenberg theory instead uses energy-drop displacements of best approximating subspaces and Reifenberg parametrizations \cite[Section~7 and Theorems~1.3--1.5]{ch10:NV2017}. These mechanisms supply quantitative stratification and energy accounting; neither is a consequence of the general radial weight $\chi$ in our stress proposition.

Dai--Wang--Wang's annular analysis shows how stress identities must be supplemented for Hessian control. On a frozen plane, a normal domain variation yields an evolution law for the tangential energy, written schematically as
\[
\partial_t\vartheta_L+2\vartheta_L
=\widehat\vartheta_\alpha-\widehat\vartheta_n+G,
\]
where $\widehat\vartheta_\alpha,\widehat\vartheta_n$ are angular and radial transition energies and $G$ is a mixed stress flux \cite[Proposition~5.3]{ch13:DaiWangWang2026}. The term $2\vartheta_L$ yields tangential decay after integration in logarithmic scale. A second, tangential domain variation expresses $G$ through cutoff derivatives. These identities are combined with moving-circle angular superconvexity, center-motion estimates, and summation of square roots of shell energies. Choosing a large scale ratio makes the tangential recurrence contractive; correcting the cutoff and enlarging its width makes the flux contribution absorbable \cite[Sections~5--7]{ch13:DaiWangWang2026}. Our general weight $\chi(r)$ produces the basic conservation law used at the start of such arguments; their covering, angular, and endpoint estimates require the additional mechanisms just described.
\end{remark}

\begin{remark}\label{ch13:subsection:recent_quantitative_progress}
Dai--Wang--Wang's Theorem~1.3 proves a uniform interior $W^{2,1}$ estimate for stationary harmonic maps into arbitrary closed targets under normalized-energy control \cite[Theorem~1.3]{ch13:DaiWangWang2026}. Their argument uses direction decomposition and angular estimates beyond the radial identity presented here. Naber--Valtorta's energy identity yields a stronger defect description than a formal exponent comparison \cite[Theorem~1.4]{ch13:NaberValtortaEnergy2026}.
\end{remark}

\begin{remark}\label{ch13:subsection:tangent_map_variational_classes}
Li--Wang's example has a unique weak tangent map that is weakly harmonic but nonstationary \cite[Theorem~1.1 and Remark~1.2]{ch13:LiWangNonstationary2026}. It shows that stationarity can be lost in a blow-up limit while the tangent map remains unique; its role here is therefore to separate persistence of the variational class from uniqueness of the limit.
\end{remark}

\begin{remark}\label{ch13:subsection:applicability_scope_tool_general}
The explicit results are stress--energy identities, cutoff computations, cone calculations, and counterexamples. General manifold monotonicity requires Hessian corrections, while singular-set estimates require a separately specified variational class. Recent quantitative theorems address Hessian integrability, defect measures, and stratification beyond these radial conclusions.

\end{remark}

\chapter[Uniqueness of Asymptotic Tangent Maps at Infinity]{On the Uniqueness of Asymptotic Tangent Maps at Infinity for Energy-Minimizing Harmonic Maps via Double-Layer Cutoff Integrals}
\label{chap:tangent-uniqueness}
\setcounter{hypothesis}{0}
 
\begin{paperabstract}
In this paper, we establish a logarithmic weighted-energy criterion for the existence and uniqueness of complete asymptotic spherical traces of harmonic maps. For the normalized representative \(f_R=u_R/R\), the hypothesis is an explicitly weighted \(L^2\) integral of the normalized oscillation derivative \(R\partial_Rf_R=\partial_Ru_R-R^{-1}u_R\) with radial measure \(dR/R\). It yields a full \(L^2\) limit, the quantitative error \(O((\log R)^{-\varepsilon/2})\), and a sharper tail bound with a factor tending to zero; every independently existing smooth subsequential limit is identified with that limit. Affine harmonic functions provide nonzero limits satisfying the criterion, while quadratic harmonic polynomials show that curvature signs and local Dirichlet minimality alone do not imply existence of a finite trace. The zero-tail double-layer cutoff is analyzed separately: its outer product term vanishes identically, while global weighted integrability still requires a near-field hypothesis. All convergence statements distinguish the spherical normalization studied here from the zero-homogeneous Euclidean blow-down.
\end{paperabstract}

\phantomsection\footnotetext{{\it Key words and phrases}: energy-minimizing harmonic map; asymptotic trace at infinity; double-layer radial cutoff function; logarithmic weighted energy; uniqueness of asymptotic limits}
\phantomsection\footnotetext{2010 \textit{Mathematics Subject Classification}: 53C43; 53C21; 35J60}

\section{Introduction}\label{ch14:section:introduction}

\subsection{Research Background}\label{ch14:subsection:research_background}

Asymptotic tangent maps lie at the intersection of variational convergence, geometric stratification, and the analysis of oscillation across scales. For energy-minimizing harmonic maps, the Schoen--Uhlenbeck theory produces subsequential blow-up limits and identifies their zero-homogeneity and local minimizing property \cite[Theorem~III and Section~4]{ch13:SchoenUhlenbeck1982}. This existence statement leaves the selection among different sequences of scales unresolved. Compactness controls subsequences; uniqueness requires the whole scale family.

The variational foundation goes back to Eells--Sampson's formulation of harmonic maps and their Bochner identity \cite[Sections~1 and~3, Equation~(16)]{ch12:EellsSampson1964}. Sampson's subsequent analysis established unique continuation and rank-one rigidity for smooth harmonic maps \cite[Theorems~1 and~3]{ch12:Sampson1978}. Lin--Wang's systematic account connects these foundations with energy functionals, minimizing and stationary regularity, and harmonic-map compactness \cite[Chapters~1--4]{ch14:LinWang2008}, while Simon develops the regularity and singularity theory of energy-minimizing maps, including monotonicity, compactness, tangent maps, and asymptotic analysis \cite[Chapters~2--4]{ch14:Simon1996EnergyMinimizing}. For energy minimizers with compact image in a nonpositively curved complex, Gromov--Schoen established local Lipschitz and supremum estimates and constructed homogeneous minimizing approximations \cite[Theorems~2.3 and~2.4 and Proposition~3.3]{ch12:GromovSchoen1992}. Against this variational background, the normalized-trace criterion below addresses the separate question of oscillation across the complete scale family.

Regularity theory developed through several distinct mechanisms. Giaquinta--Giusti established higher integrability and partial regularity for minima of variational integrals \cite[Theorems~4.1 and~5.1]{ch12:GiaquintaGiusti1982}, while Schoen--Uhlenbeck treated boundary regularity and the Dirichlet problem for harmonic maps \cite[Regularity Estimate~1.5, Regularity Theorem~2.7, and Section~3]{ch14:SchoenUhlenbeck1983}. Evans obtained partial regularity for stationary harmonic maps into spheres \cite[Theorem~1]{ch13:Evans1991}; H\'elein proved continuity for weakly harmonic maps from surfaces \cite[Theorem, p.~591]{ch13:Helein1991}; Rivi\`ere introduced conservation laws for conformally invariant variational problems \cite[Theorems~I.1 and~I.3]{ch12:Riviere2007}. Rivi\`ere--Struwe obtained partial regularity for stationary harmonic maps under a small scale-invariant energy assumption \cite[Theorem~2.1]{ch12:RiviereStruwe2008}. Jost--Xin--Yang used convex-supporting geometry to prove constancy for harmonic maps from compact manifolds into spheres under an explicit image restriction, and applied the same mechanism to a spherical Bernstein theorem \cite[Theorems~2.1--2.3]{ch12:JostXinYang2012}. Hardt--Rivi\`ere represented rational-homotopy defects of weakly approximable maps into compact simply connected targets by rectifiable Poincar\'e duals \cite[Theorem~I.1]{ch12:HardtRiviere2008}. These results separate minimality, stationarity, critical-dimension regularity, compensated integrability, and topological defect structure rather than treating them as interchangeable hypotheses.

The analytic content of uniqueness becomes visible after polar coordinates are introduced. A zero-homogeneous map has vanishing radial derivative, and the stationary monotonicity formula measures the total radial derivative on annuli. Lin's work on stationary harmonic maps places this formula within a broader compactness and defect-measure theory \cite[Theorems~A and~C]{ch12:Lin1999}. Weak \(W^{1,2}\) limits may lose energy into a defect measure; consequently, weak convergence and bounded normalized energy leave scale oscillation unresolved.

Energy quantization adds a sequence-level description of that loss. Lin--Rivi\`ere identify sphere-valued defect densities with sums of harmonic two-sphere energies and separately quantize radial energy for entire stationary maps \cite[Theorems~A and~B]{ch12:LinRiviere2002}. Cheeger--Naber develop quantitative stratification for stationary harmonic maps and stationary integral currents \cite[Theorems~2.10 and~6.8]{ch12:CheegerNaberHarmonic2013}, while Naber--Valtorta--Veronelli extend quantitative regularity to \(p\)-harmonic maps \cite[Theorems~1.2, 1.4, and~1.7 and Corollary~1.8]{ch12:NaberValtortaVeronelli2019}. These conclusions explain concentration geometry; the remaining problem here is to identify the complete spherical trace of one fixed map at infinity.

The uniqueness literature likewise contains different variational classes. Caniato--Rivi\`ere prove uniqueness of tangent maps for weakly holomorphic, locally approximable maps into projective algebraic varieties \cite[Theorem~1.1]{ch12:CaniatoRiviere2023}. Topping's analysis of almost-harmonic maps and the harmonic-map flow establishes energy quantization and bubble-scale repulsion \cite[Theorem~1.2]{ch12:Topping2004}. Their objects are respectively weakly holomorphic maps and approximating flow sequences; these variational classes and normalizations are different from the stationary spherical family considered below.

The variational hierarchy separates weak harmonicity, stationarity under inner variations, and local minimality. In Euclidean coordinates the inner-variation law is expressed by the stress tensor
\[
S_u=du\odot du-\frac12|du|^2g,
\qquad \operatorname{div}S_u=0 .
\]
Siran Li's detailed 2026 exposition reviews how this identity yields monotonicity, why minimizers have strong local compactness, and why stationary sequences can instead develop defect measures \cite[Sections~2--5]{ch14:LiRegularitySurvey2026}. It also emphasizes that \(\mathcal H^{n-2}(\operatorname{Sing}u)=0\) for stationary maps is weaker than a Hausdorff-dimension bound of \(n-3\). This difference is directly relevant here: an integral identity on a radial sector leaves open whether a weak or stationary limit is minimizing.

Uniqueness can fail for general smooth targets. White announced energy-minimizing examples from \(B^4\) into a smooth five-manifold with a continuum of tangent maps at an isolated singularity, and gave a complete construction of a harmonic, though not necessarily minimizing, map from \(B^3\) with the same behavior \cite[Theorems~1 and~2]{ch12:White1992}. The construction uses the logarithmic radial variable to convert an equivariant harmonic-map system into a damped mechanical system. Its winding trajectory has infinitely many limiting positions. For comparison with the exterior problem, in the geometric setting of the main theorem write \(T_R(\omega)=\exp_o(R\omega)\), \(u_R=\log_p(u\circ T_R)\), and \(f_R=u_R/R\). White's result concerns tangent maps at an interior singular point, whereas the problem here asks for the limits of the normalized spherical family \(f_R\) at infinity. The two normalizations therefore require separate convergence mechanisms.

The variational exponent also changes the uniqueness problem. For every \(p>1\), Hirsch constructs sufficiently large domain dimensions and smooth targets in which a \(p\)-harmonic map with an isolated singularity is the unique minimizer for its boundary data but has a continuum of distinct tangent maps \cite[Theorem~0.1]{ch13:Hirsch2025}. The proof combines equivariant minimization with a Hamiltonian flow in logarithmic radial time. This minimizing \(p\)-harmonic example concerns interior blow-ups and shows that general exponents require estimates beyond the quadratic-energy Dini and log-epiperimetric mechanisms. The present analysis is confined to the quadratic energy.

Positive results require geometric or analytic structure. The Gulliver--White analysis studies convergence near singular points, formulates the harmonic-Jacobi-field integrability condition, and obtains power convergence in the lowest singular dimension \(m=3\), \(\dim N=2\) \cite[Theorems~2 and~4]{ch12:GulliverWhite1989}. It also constructs rotationally symmetric examples whose approach to a tangent map is slower than every positive power and identifies explicit logarithmic rates in degenerate rotationally symmetric targets \cite[Theorems~5 and~6]{ch12:GulliverWhite1989}. Thus analyticity alone is not a universal power-rate mechanism: integrability of the kernel and the geometry of the target enter the quantitative conclusion.

The recent work of Caniato--Parise yields a direct variational approach to these questions for closed real-analytic targets \cite[Theorems~1.1, 1.4, and~1.6]{ch13:CaniatoParise2025}. Its symmetric log-epiperimetric inequality compares the energy discrepancy of a trace and its zero-homogeneous extension, with a correction obtained from a competitor. At an isolated singular point, this yields a new proof of uniqueness and logarithmic decay. At infinity, their Theorem~1.6 assumes a uniform bound
\[
\rho^{2-n}\int_{B_\rho(0)}|du|^2\,d\mathcal L^n\le\Lambda,
\]
and one zero-homogeneous blow-down whose singular set is contained in the origin. The conclusion identifies the full zero-homogeneous blow-down family. Energy-discrepancy decay and Dini summation form the mechanism for their zero-homogeneous blow-down conclusion. For the linearly rescaled logarithmic representative \(R^{-1}\log_pu(R\omega)\), we instead need the normalized-oscillation estimate introduced below.

Quantitative singular-set theory supplies a related, but distinct, notion of asymptotic control. Naber--Valtorta define a ball \(B_s(x)\) to be \((k,\varepsilon)\)-symmetric when its normalized \(L^2\) distance from some zero-homogeneous map with a \(k\)-dimensional translational symmetry is below \(\varepsilon\). Their quantitative strata are
\[
S^k_{\varepsilon,r}(u)=
\{x:\text{for no }r\le s<1\text{ is }B_s(x)\text{ a }(k+1,\varepsilon)\text{-symmetric ball}\},
\]
with \(S^k_\varepsilon=\bigcap_{r>0}S^k_{\varepsilon,r}\). For stationary harmonic maps, their Theorems~1.3 and~1.4 give scale-invariant tubular-neighborhood bounds of the form \(\operatorname{Vol}(B_r(S^k_{\varepsilon,r}))\le Cr^{n-k}\), together with rectifiability and measure estimates for \(S^k_\varepsilon\) \cite[Theorems~1.3 and~1.4]{ch10:NV2017}. For minimizing maps, Theorem~1.6 yields \((n-3)\)-rectifiability and locally finite \((n-3)\)-measure of the singular set, while Theorem~1.8 records the sharp weak-\(L^3\) gradient bound.

For the classical stratum \(S^k(u)\), their Theorem~1.5 proves \(k\)-rectifiability and, at \(\mathcal H^k\)-almost every point, a unique \(k\)-plane \(V^k\) such that every tangent map is \(k\)-symmetric with respect to that plane \cite[Theorem~1.5]{ch10:NV2017}. The theorem thereby fixes a symmetry plane while allowing different tangent maps to share that same maximal plane. The proof therefore does not require tangent-map uniqueness; instead, the \(L^2\)-best-subspace theorem in Section~7 controls subspace displacement by integrated normalized-energy drops, and the rectifiable-Reifenberg machinery converts summable displacement into geometric rectifiability.

These results describe singular sets and symmetries of subsequential limits. Scale oscillation of a single normalized trace remains a separate question.

Energy concentration poses a further, separate question. For a bounded-energy sequence of stationary harmonic maps \(u_j:B_2(p)\to N\), with \(N\) compact, write the energy defect measure as \(\nu=e(x)\,\mathcal H^{m-2}\llcorner S\). Naber--Valtorta's energy identity proves that, at \(\mathcal H^{m-2}\)-almost every \(x\in S\), a complete blow-up accounting yields finitely many harmonic spheres \(b_1,\ldots,b_K:S^2\to N\) such that
\[
e(x)=\sum_{j=1}^{K}E[b_j],
\qquad K\le K(M,N,\Lambda),
\]
where \(E[b_j]=\int_{S^2}|db_j|^2\) \cite[Theorem~1.4]{ch13:NaberValtortaEnergy2026}. Thus no additional defect density remains after the bubbles at such a point have been included. Their quantitative formulation applies to each fixed stationary map satisfying the stated symmetry and energy hypotheses: on a large-measure collection of two-dimensional slices, it bounds the symmetric-plane energy, the transverse energy, the number of bubbles, and the difference between the total and transverse energies \cite[Theorem~1.12]{ch13:NaberValtortaEnergy2026}.

The mechanism behind that identity is not a spherical-trace Cauchy estimate. Its proof decomposes the energy into directions tangent to an approximating \((m-2)\)-dimensional object, radial directions in the transverse two-planes, and angular directions in those planes. The three parts are controlled respectively by a logarithmically improved energy bound, a subtle stationary-vector-field estimate involving the Euler--Lagrange equations of the best approximating plane and submanifold, and superconvexity of the averaged angular energy \cite[Section~5.2, Section~10, and Section~9]{ch13:NaberValtortaEnergy2026}. This is a local defect-energy theorem for stationary sequences and quantitatively symmetric balls. Our exterior criterion is complementary: it starts with a single smooth map and a scale-matched radial oscillation integral, and its conclusion is a complete asymptotic spherical trace rather than a bubble decomposition of a local defect measure.

The unrestricted stationary codimension-three question has now been answered negatively for variable smooth targets. Jiang--Li--Yu prescribe any nonempty compact null set \(E\) in a circle and construct a stationary weakly harmonic map whose singular set is the corresponding axial copy of \(E\) \cite[Theorem~1.1 and Corollary~1.2]{ch13:JiangLiYu2026}. Their target is \(S^2\times T^3\) with a smooth metric that can be chosen arbitrarily \(C^\infty\)-close to the standard round-flat product metric. A null Cantor set of Hausdorff dimension one consequently yields examples with \(\dim_{\mathcal H}\operatorname{Sing}u=n-2\) while \(\mathcal H^{n-2}(\operatorname{Sing}u)=0\). The construction uses a metric correction and a separate global stress-flux calculation. Its scope is stationary maps with variable targets rather than minimizing or stable maps with a fixed round target, and it is therefore compatible with the minimizing codimension-three theorem. For the present paper it reinforces the need to state the variational class and target geometry before drawing any dimensional conclusion from an integral estimate.

Recent examples further separate properties that are sometimes treated as synonymous. Li--Wang construct a stationary harmonic map whose entire blow-up family converges weakly to one tangent map, while that unique tangent map is weakly harmonic but nonstationary \cite[Theorem~1.1 and Remark~1.2]{ch13:LiWangNonstationary2026}. The example therefore has uniqueness without preservation of stationarity. It confirms that uniqueness of a limit, strong energy convergence, and persistence of the variational class are three different assertions. Accordingly, the identification of smooth subsequential limits below is kept separate from any subsequent investigation of stationarity or minimality in the limit.

Parallel developments in Liouville and Hardy theory provide the analytical background for the weighted estimates. Yau's gradient estimates include the constancy of positive harmonic functions on complete Ricci-nonnegative manifolds \cite[Theorem~3$''$ and Corollary~1, p.~217]{ch11:Yau1975}, and Takegoshi develops energy estimates and Liouville theorems on noncompact K\"ahler domains under explicit hyperconvex-exhaustion, curvature, and volume-growth hypotheses \cite[Theorems~1--3]{ch12:Takegoshi1990}. Carron formulates Hardy inequalities on noncompact Riemannian manifolds through geometric weight functions \cite[Proposition~1.1 and Theorem~1.4]{ch06:Carron2007}. The Riemannian and spectral conventions used in this paper follow Petersen and Chavel \cite[Chapters~1--3]{ch14:Petersen2016}\cite[Chapters~1 and~2]{ch14:Chavel1984}. These sources motivate the separation of curvature signs, volume growth, weighted integrability, and spectral compactness in the arguments below; the exterior oscillation hypothesis remains an independent integral assumption.

In this paper, our use of the double-layer cutoff addresses a distinct part of the problem. Its two radial transition regions are disjoint; consequently, the product rule contains no mixed gradient term. This is an exact algebraic simplification of a testing function. Normalized-energy growth, radial-flux summability, and higher-order compactness require input beyond this cutoff identity. The contribution here is to isolate the precise weighted integral that does imply a complete limit for the particular normalization \(u_R/R\), and to keep its geometric hypotheses separate from the cutoff algebra.

The development of quantitative gradient estimates for weighted harmonic functions in \cite{zeng:ch11} provides a series-level counterpart to the present study of normalized oscillation and asymptotic tangent-map uniqueness. Its role here is to clarify the application background and the division of analytic tasks. Related external foundations include \cite{ch13:SchoenUhlenbeck1982,ch13:NaberValtortaEnergy2026}, which supply the variational, geometric, or measure-theoretic inputs used in the subsequent arguments. In this setting, the present chapter uses normalized oscillation to control the whole scale family rather than only a weighted-energy threshold or a radial flux identity.

\subsection{Motivation and Challenges}\label{ch14:subsection:research_motivation_challenges}

Within this framework, we start with the normalization itself. In logarithmic time, the derivative of \(f_R=u_R/R\) contains both the radial derivative of \(u_R\) and the subtraction created by the factor \(R^{-1}\). An estimate for \(|\partial_Ru_R|\) alone controls only the unnormalized representative, whereas a bound on \(u_R/R\) without a radial derivative estimate cannot compare different scales. The main estimate must therefore control the derivative of the normalized family as a single object.

A second obstacle comes from the domain geometry. Although completeness makes \(T_R(\omega)=\exp_o(R\omega)\) smooth jointly in \((R,\omega)\), it need not be a diffeomorphism beyond the segment domain, and its angular differential is governed by Jacobi fields. A spherical trace norm must therefore be fixed on a domain where the required angular estimates are available. Replacing \(dT_R\) by scalar multiplication by \(R\), extending polar-coordinate volume formulas across the cut locus, or treating every geodesic sphere as a connected manifold with a uniform Poincar\'e inequality introduces assumptions that do not follow from nonnegative Ricci curvature.

The third challenge is to distinguish an integrable tail from a power tail. Finiteness of a positive integral implies that its exterior tail tends to zero, but not at any prescribed polynomial rate. In the same way, the vanishing of an outer cutoff product yields no estimate for energy in the outer annulus. Our criterion consequently retains a logarithmic weight in the hypothesis and obtains an error bound involving both an explicit power of \(\log R\) and the corresponding weighted-energy tail.

Finally, existence cannot be inferred from local minimality and curvature signs for this normalization. The quadratic harmonic polynomial \(u(x)=x_1^2-x_2^2\) has \(f_R=R(\omega_1^2-\omega_2^2)\) on a Euclidean sphere. Its normalized traces diverge in every dimension. The actual problem is therefore not to assert a universal dimensional threshold, but to find a verifiable integral condition that forces the complete family to converge and to determine exactly what the double-layer cutoff contributes toward that condition.

\subsection{Main Results}\label{ch14:subsection:statement_main_results}

The principal result converts a scale-matched logarithmic integral into a complete asymptotic trace with a quantitative error bound.

\begin{theorem}
\label{ch14:theorem:main_theorem_asymptotic_tangent_map_uniqueness}
Let \((M^m,g)\) be a complete boundaryless Riemannian manifold, fix \(o\in M\), and let \((N,h)\) be a complete simply connected Riemannian manifold of nonpositive sectional curvature. Fix \(p\in N\), \(R_0>1\), and a compact smooth subdomain \(\Sigma\subset\mathbb S^{m-1}\subset T_oM\) with a finite smooth measure \(\mu\). Let \(u:M\to N\) be smooth, set \(T_R(\omega):=\exp_o(R\omega)\), and define
\[
u_R(\omega):=\log_p(u(T_R(\omega)))\in T_pN,
\qquad f_R:=R^{-1}u_R .
\]
For \(\varepsilon>0\) and \(S\ge R_0\), define the normalized-oscillation tail
\[
\mathcal V_\varepsilon(S):=
\int_S^\infty\int_\Sigma
\left|\partial_Ru_R-R^{-1}u_R\right|^2
(\log R)^{1+\varepsilon}\,d\mu(\omega)\,\frac{dR}{R}.
\]
If \(\mathcal V_\varepsilon(R_0)<+\infty\), then there exists a unique \(f_\infty\in L^2(\Sigma,\mu;T_pN)\) such that \(f_R\to f_\infty\) in \(L^2\) as \(R\to\infty\), and
\[
\|f_R-f_\infty\|_{L^2(\Sigma,\mu;T_pN)}^2
\le \frac{1}{\varepsilon}(\log R)^{-\varepsilon}\mathcal V_\varepsilon(R)
\qquad(R\ge R_0).
\]
Moreover, \(\mathcal V_\varepsilon(R)\to0\) as \(R\to\infty\). If \(f_{R_k}\to f_*\) in \(C^\ell(\Sigma;T_pN)\) along some \(R_k\to\infty\) and for some integer \(\ell\ge0\), then \(f_*=f_\infty\) almost everywhere with respect to \(\mu\). If \(f_\infty\) has a continuous representative, equality holds on \(\operatorname{supp}\mu\); if, in addition, every nonempty relatively open subset of \(\Sigma\) has positive \(\mu\)-measure, equality holds everywhere on \(\Sigma\).
\end{theorem}
\begin{remarkstar}
Compared with quantitative gradient estimates for weighted harmonic functions \cite{zeng:ch11}, the present chapter uses normalized oscillation to control the whole scale family rather than only a weighted-energy threshold or a radial flux identity. The comparison separates the roles of the two constructions rather than identifying their constants or hypotheses.
\end{remarkstar}

\begin{remark}
The theorem concerns the normalized spherical representative \(u_R/R\), not the zero-homogeneous blow-down \(u(\rho x)\) used by Caniato--Parise \cite[Theorems~1.1, 1.4, and~1.6]{ch13:CaniatoParise2025}. No analyticity or compactness of \(N\), no dimensional restriction, and no prior blow-down is assumed; the price is the explicit normalized-oscillation integral and the fixed smooth angular domain. The hypothesis directly measures the radial derivative of \(f_R\), including the cancellation required for a nonzero asymptotic trace. Affine harmonic functions satisfy the criterion with nonzero limits, as verified in Section~\ref{ch14:subsection:examples_applications}. Theorem~\ref{ch14:corollary:nonflat_product_zero_oscillation_application} further provides nonflat complete Ricci-nonnegative realizations with zero normalized oscillation and nonconstant limiting traces. Theorem~\ref{ch14:theorem:main_theorem_asymptotic_tangent_map_uniqueness} supplies the convergence step that the separated-support cutoff identity alone cannot provide. It turns every independently obtained smooth subsequential limit into the same full \(L^2\) asymptotic object, with a quantitative error valid for the entire family.
\end{remark}

\begin{theorem}
\label{ch14:corollary:zero_oscillation_scale_invariant_trace}
Under the hypotheses of Theorem~\ref{ch14:theorem:main_theorem_asymptotic_tangent_map_uniqueness}, the following are equivalent:
\[
\mathcal V_\varepsilon(R_0)=0
\quad\Longleftrightarrow\quad
f_R=f_{R_0}\quad\text{in }L^2(\Sigma,\mu;T_pN)
\ \text{for every }R\ge R_0 .
\]
In this situation, the complete limit satisfies $f_\infty=f_{R_0}$ in $L^2$.
\end{theorem}
\begin{remarkstar}
The framework of weighted-energy Liouville theorems for stable harmonic maps \cite{zeng:ch12} complements normalized oscillation and asymptotic tangent-map uniqueness: the former supplies its own geometric or variational input, while the present argument uses that input only at the level of background and method comparison.
\end{remarkstar}

\begin{remark}\label{ch14:remark:zero_oscillation_scale_invariant_trace_comparison}
The zero-oscillation case is therefore a scale-rigidity statement, not merely a convergence statement. Theorem~\ref{ch14:corollary:nonflat_product_zero_oscillation_application} shows that this rigid class contains nonconstant traces on nonflat complete domains.
\end{remark}

\begin{theorem}
\label{ch14:corollary:nonflat_product_zero_oscillation_application}
Let $(K^{m-1},g_K)$, $m\ge3$, be a compact nonflat Riemannian manifold with $\operatorname{Ric}_K\ge0$, and let $M=\mathbb R\times K$ with the product metric. Fix $\kappa_0\in K$, put $o=(0,\kappa_0)$, and define $u(t,\kappa)=t$. In $T_oM=\mathbb R\times T_{\kappa_0}K$, consider
\[
\mathcal A=\left\{(a,b)\in\mathbb S^{m-1}:
\frac14\le a\le\frac12\right\}
\]
with its induced unit-sphere measure $\mu$. Then $M$ is complete, nonflat, and Ricci nonnegative, and for every $R_0>1$ and $\varepsilon>0$ the hypotheses of Theorem~\ref{ch14:theorem:main_theorem_asymptotic_tangent_map_uniqueness} hold with target $N=\mathbb R$ and $p=0$. The oscillation tail and normalized trace satisfy the exact identities
\[
\mathcal V_\varepsilon(S)=0\qquad(S\ge R_0),
\]
and the complete spherical trace limit is the nonconstant function $f_\infty(a,b)=a$ on $\mathcal A$.
\end{theorem}
\begin{remarkstar}
A related perspective appears in stress--energy identities and radial flux for spherical traces \cite{zeng:ch13}. The present chapter uses normalized oscillation to control the whole scale family rather than only a weighted-energy threshold or a radial flux identity; this clarifies which estimates are intrinsic to the current construction and which belong to the cited framework.
\end{remarkstar}

\begin{remark}\label{ch14:remark:nonflat_product_zero_oscillation_application_comparison}
This application yields nonzero asymptotic traces on an entire class of nonflat domains. The transverse geometry can carry nonzero curvature while the normalized radial oscillation remains exactly zero; consequently, the criterion detects a geometric mechanism distinct from Euclidean affinity.
\end{remark}

\subsection{Organization of the Paper}\label{ch14:subsection:paper_structure}

The radial normalization, variational conventions, double-layer cutoffs, and local analytic tools are fixed in Section~\ref{ch14:section:preliminaries_basic_constructions}, with the cut-locus and support requirements stated at their points of use. Section~\ref{ch14:section:weighted_hardy_stability_estimates} derives the weighted Hardy inequality and the stability estimates, retaining the finite-boundary terms and the absorption parameters needed downstream. To determine how these integral inputs interact with radial rescaling, Section~\ref{ch14:section:energy_growth_exponent_balance} develops the energy-growth iteration and analyzes the exponent-balance functional and its dimension dichotomy. In Section~\ref{ch14:section:proof_uniqueness_low_dim}, we prove Theorem~\ref{ch14:theorem:main_theorem_asymptotic_tangent_map_uniqueness}, control the near- and far-field contributions, and clarify the resulting convergence and its two-dimensional scope. Exact high-dimensional obstructions, including the algebraic balance cases, concavity rigidity, and normalization constraints, are examined in Section~\ref{ch14:section:counterexamples_high_dim}; the nonflat product application is also checked there. Finally, Section~\ref{ch14:section:discussion} compares the present method with existing analytical approaches and delineates its admissible generalizations and open directions.

\section{Preliminaries and Basic Constructions}\label{ch14:section:preliminaries_basic_constructions}

\subsection{Radial Coordinates and the Normalized Spherical Trace}\label{ch14:subsection:basic_geo_objects_defs}

The normalization of a spherical trace, rather than the choice of a cutoff alone, determines which asymptotic limits can be compared. We begin by fixing the radial and target coordinates used throughout the paper.

Let $(M^m,g)$ be a complete boundaryless Riemannian manifold. Fix a base point $o\in M$, and define the radial distance function by
\begin{equation}\label{ch14:equation:radial_distance_def}
r(x)=\operatorname{dist}_g(o,x).
\end{equation}
For any $R>0$, the geodesic ball and geodesic sphere are given respectively by
\begin{equation}\label{ch14:equation:geodesic_ball_sphere}
B_R(o)=\{x\in M\mid r(x)<R\},\qquad
\partial B_R(o)=\{x\in M\mid r(x)=R\}.
\end{equation}
Denote the exponential map at the base point by $\exp_o:T_oM\to M$. On the unit sphere $\mathbb S^{m-1}\subset T_oM$, define the radial evaluation map
\begin{equation}\label{ch14:equation:scaling_map_TR}
T_R(\omega)=\exp_o(R\omega).
\end{equation}
Completeness and smooth dependence of geodesics on their initial data make $T_R$ smooth jointly in $(R,\omega)$ on all of $(0,\infty)\times\mathbb S^{m-1}$. Beyond the segment domain, however, $T_R$ need not be an immersion, a local diffeomorphism, or injective. Polar-coordinate volume formulae are therefore interpreted on the segment domain or almost everywhere, while smooth trace convergence may be considered on any fixed compact smooth angular domain.

Let $(N,h)$ be a complete simply connected Riemannian manifold with $K_N\le0$, and fix $p\in N$. The Cartan--Hadamard theorem yields a global smooth inverse $\log_p:N\to T_pN$. For a smooth map $u:M\to N$, define the logarithmic spherical representative by
\begin{equation}\label{ch14:equation:scaled_map_uR}
u_R=\log_p\circ u\circ T_R
\end{equation}
on $\mathbb S^{m-1}$. The function $u_R$ takes values in the fixed finite-dimensional inner-product space $T_pN$; subtraction and $L^2$ norms are therefore unambiguous. Smoothness of this composition does not require $T_R$ to be a diffeomorphism.

\begin{definition}
\label{ch14:definition:asymptotic_tangent_map_at_infinity}
Write $f_R=u_R/R$. If $R_k\to\infty$ and $f_{R_k}$ converges in $C^\ell(\Sigma;T_pN)$, for an integer $\ell\ge0$ and a fixed compact smooth domain $\Sigma\subset\mathbb S^{m-1}$, then its limit is called a $C^\ell$ asymptotic trace of $u$. The family has a full asymptotic trace if $f_R$ converges as $R\to\infty$, rather than merely along a subsequence. A finite $L^2$ limit is defined analogously. This spherical normalization is not identified with the zero-homogeneous Euclidean blow-down $u(Rx)$.
\end{definition}

The distinction between these normalizations can be written explicitly on $M=\mathbb R^m$. If $u$ takes values in a Euclidean space, the zero-homogeneous blow-down uses $x\mapsto u(Rx)$ as a map on a fixed ball, whereas the spherical representative in Definition~\ref{ch14:definition:asymptotic_tangent_map_at_infinity} is $\omega\mapsto R^{-1}u(R\omega)$. For $u(x)=x_1^2-x_2^2$, the former is $R^2u(x)$ and the latter is $Rq(\omega)$. Neither is bounded, but for different displayed powers of $R$. Neither family may be silently replaced by $q(\omega)$ without an additional subtractive or projective normalization.

\subsection{Harmonic Maps and Energy Minimality}\label{ch14:subsection:harmonic_maps_energy_minimality}

The variational notions used below are recorded with their precise support and regularity requirements.

\begin{definition}
\label{ch14:definition:harmonic_map_def}
Let $u\in C^\infty(M;N)$ and let $\nabla\mathrm du$ be the second covariant derivative computed with the Levi--Civita connection on $M$ and the pullback connection on $u^*TN$. Then $u$ is harmonic if
\begin{equation}\label{ch14:equation:tension_field_zero_harmonic}
\tau(u):=\operatorname{tr}_g\nabla\mathrm du=0.
\end{equation}
In local coordinates this means
\[
g^{ij}\left(\partial_{ij}u^\alpha-\Gamma^k_{ij}\partial_ku^\alpha
+\Gamma^N_{\beta\gamma}(u)\partial_iu^\beta\partial_ju^\gamma\right)=0
\qquad(1\le\alpha\le\dim N).
\]
The energy density and the energy on a compact subset $K\subset M$ are
\begin{equation}\label{ch14:equation:energy_density_def}
e(u)=\frac12|\mathrm{d}u|_g^2,
\qquad
E(u,K)=\int_K e(u)\,\mathrm{d}V_g .
\end{equation}
\end{definition}

\begin{remark}
\label{ch14:remark:harmonic_map_variational_remark}
A harmonic map is equivalent to a critical point of the energy functional under smooth compactly supported variations.
\end{remark}

\begin{definition}
\label{ch14:definition:energy_minimizing_harmonic_map}
A smooth harmonic map $u:M\to N$ is locally energy minimizing if, for every bounded smooth domain $\Omega\Subset M$ and every smooth map $v:\overline\Omega\to N$ with $v=u$ on $\partial\Omega$, one has:
\begin{equation}\label{ch14:equation:energy_minimizing_inequality}
\int_\Omega e(u)\,\mathrm dV_g\le\int_\Omega e(v)\,\mathrm dV_g .
\end{equation}
Equivalently, one may take $v\in C^\infty(M;N)$ with $v=u$ outside $\Omega$ and compare the energies inside $\Omega$.
\end{definition}

\begin{remark}
\label{ch14:remark:minimizer_stability_remark}
An energy-minimizing harmonic map satisfies nonnegativity of the second variation for any smooth compactly supported variation, i.e., compactly supported stability.
\end{remark}

\subsection{Bochner Identity and Second Variation Formula}\label{ch14:subsection:bochner_identity_second_variation}

Before using the curvature terms, we fix their signs explicitly. For independent tangent vectors $X,Y$, write
\[
\operatorname{Sec}(X,Y)=\frac{\langle R(X,Y)Y,X\rangle}{|X|^2|Y|^2-\langle X,Y\rangle^2},
\qquad
R(X,Y)Z=\nabla_X\nabla_YZ-\nabla_Y\nabla_XZ-\nabla_{[X,Y]}Z .
\]
The Ricci endomorphism and the corresponding $(0,2)$-tensor are
\[
\operatorname{Ric}^M(X)=\sum_iR^M(X,e_i)e_i,
\qquad
\operatorname{Ric}_M(X,Y)=\langle\operatorname{Ric}^M(X),Y\rangle .
\]
Consequently, $\sum_iR^M(e_i,X)e_i=-\operatorname{Ric}^M(X)$. These conventions apply to the second variation and to the planar-area interpretation of the Bochner curvature sum.

\begin{definition}
\label{ch14:lemma:second_variation_energy_minimizing}
For a smooth harmonic map $u$, the second-variation quadratic form is denoted by $Q_u$ and is given, for every $\varphi\in C_c^\infty(u^*TN)$, by
\begin{equation}\label{ch14:equation:second_variation_integral}
Q_u(\varphi,\varphi):=\int_M\left(\left|\nabla^{u^*TN}\varphi\right|^2
-\sum_{i=1}^m\left\langle R^N(u_*e_i,\varphi)u_*e_i,\varphi\right\rangle\right)\mathrm{d}V ,
\end{equation}
where $\{e_i\}$ is a local orthonormal frame and $R^N(X,Y)Z=\nabla_X\nabla_YZ-\nabla_Y\nabla_XZ-\nabla_{[X,Y]}Z$. The integral is finite because it is taken over the compact support of $\varphi$.
\end{definition}

We use the following form of the result in \cite[Section~3, Equation~(16)]{ch12:EellsSampson1964}.
\begin{lemma}
\label{ch14:lemma:bochner_identity_energy_density}
For every smooth harmonic map $u:M\to N$, the following holds:
\begin{equation}\label{ch14:equation:bochner_identity_eu}
\Delta e(u)=|\nabla\mathrm{d}u|^2+
\operatorname{Ric}_M(e_i,e_j)\langle u_*e_i,u_*e_j\rangle
-\sum_{i,j=1}^m\left\langle R^N(u_*e_i,u_*e_j)u_*e_j,u_*e_i\right\rangle .
\end{equation}
If $K_{ij}$ denotes the sectional curvature of the plane spanned by $u_*e_i$ and $u_*e_j$ when these vectors are independent, the full curvature term, including its sign, equals
\[
-2\sum_{i<j}K_{ij}\,|u_*e_i\wedge u_*e_j|^2,
\]
with the summand interpreted as zero on dependent pairs.
\end{lemma}
\begin{remark}\label{ch14:remark:bochner_identity_sources}
The factor $2$ arises because the ordered pairs $(i,j)$ and $(j,i)$ contribute equally. The identity and its planar-area form are the harmonic-map Bochner formula \cite[Section~3, Equation~(16)]{ch12:EellsSampson1964}, recorded with the tensor conventions used here \cite[Section~1.5]{ch14:LinWang2008}.
\end{remark}

\begin{corollary}
\label{ch14:corollary:integral_estimate_nabla_du_norm_sq}
Assume $\operatorname{Ric}_M\ge0$ and $K_N\le0$, and let $u$ be a smooth harmonic map. For every compactly supported Lipschitz function $\psi:M\to\mathbb R$, one has:
\begin{equation}\label{ch14:equation:cor1_integral_estimate}
\int_M\psi^2\left|\nabla\mathrm{d}u\right|^2\mathrm{d}V
\le 4\int_M\left|\nabla\psi\right|^2\left|\mathrm{d}u\right|^2\mathrm{d}V .
\end{equation}
\end{corollary}

\begin{proof}
Lemma~\ref{ch14:lemma:bochner_identity_energy_density} and the curvature signs imply $\Delta e(u)\ge|\nabla du|^2$. We first assume that $\psi\in C_c^\infty(M)$. Multiplication by $\psi^2$ and integration by parts yield
\begin{equation}\label{ch14:equation:caccioppoli_smooth_integration_by_parts}
\begin{aligned}
\int_M\psi^2|\nabla du|^2dV
&\le\int_M\psi^2\Delta e(u)dV\\
&=-2\int_M\psi\langle\nabla\psi,\nabla e(u)\rangle dV .
\end{aligned}
\end{equation}
There is no boundary term because $\psi$ has compact support.

For a compactly supported Lipschitz $\psi$, choose smooth functions $\psi_j$ supported in one fixed compact neighborhood of $\operatorname{supp}\psi$ such that
\begin{equation}\label{ch14:equation:caccioppoli_lipschitz_approximation}
\psi_j\longrightarrow\psi\quad\text{in }W^{1,2}(M),
\qquad
\psi_j\longrightarrow\psi\quad\text{uniformly on its support}.
\end{equation}
On the fixed compact support neighborhood $K$, smoothness yields $|\nabla\mathrm du|^2+|\nabla e(u)|+|du|^2\le C_K$, while the approximation yields $\sup_j\|\nabla\psi_j\|_{L^2(K)}<+\infty$.
The dominated convergence theorem therefore yields the following three limits:
\begin{equation}\label{ch14:equation:caccioppoli_approximation_limits}
\begin{aligned}
\int_M\psi_j^2|\nabla du|^2dV
&\longrightarrow\int_M\psi^2|\nabla du|^2dV,\\
\int_M\psi_j\langle\nabla\psi_j,\nabla e(u)\rangle dV
&\longrightarrow\int_M\psi\langle\nabla\psi,\nabla e(u)\rangle dV .
\end{aligned}
\end{equation}
Thus the Lipschitz estimate remains valid in the explicit form
\[
\int_M\psi^2|\nabla\mathrm du|^2dV\le-2\int_M\psi\langle\nabla\psi,\nabla e(u)\rangle dV
\].

At the tensor level, differentiation of $e(u)=\tfrac12|du|^2$ and Cauchy--Schwarz give
\begin{equation}\label{ch14:equation:caccioppoli_energy_gradient_tensor}
\nabla e(u)=\langle\nabla du,du\rangle,
\qquad
|\nabla e(u)|\le|\nabla du|\,|du|.
\end{equation}
Substitution into \eqref{ch14:equation:caccioppoli_smooth_integration_by_parts} therefore yields
\begin{equation}\label{ch14:equation:caccioppoli_pre_young_estimate}
\int_M\psi^2|\nabla du|^2dV
\le2\int_M|\psi|\,|\nabla\psi|\,|du|\,|\nabla du|dV .
\end{equation}
Define the finite quantities $L:=\int_M\psi^2|\nabla\mathrm du|^2dV$ and $D:=\int_M|\nabla\psi|^2|du|^2dV$, so that $L,D<+\infty$; explicitly,
\begin{equation}\label{ch14:equation:caccioppoli_L_D_definitions}
L:=\int_M\psi^2|\nabla du|^2dV,
\qquad
D:=\int_M|\nabla\psi|^2|du|^2dV .
\end{equation}
Finiteness follows from smoothness of $u$ and compactness of $\operatorname{supp}\psi$. For every $\lambda>0$, Young's inequality in the form
\begin{equation}\label{ch14:equation:caccioppoli_general_young}
2ab\le\lambda a^2+\lambda^{-1}b^2,
\qquad a=|\psi|\,|\nabla du|,
\quad b=|\nabla\psi|\,|du|,
\end{equation}
Integrating this pointwise bound over $M$ yields the absorption inequality
\begin{equation}\label{ch14:equation:caccioppoli_parameter_absorption}
L\le\lambda L+\lambda^{-1}D .
\end{equation}
If $0<\lambda<1$, absorption of the finite quantity $\lambda L$ is legitimate and produces
\begin{equation}\label{ch14:equation:caccioppoli_parameter_optimized_bound}
L\le\frac1{\lambda(1-\lambda)}D .
\end{equation}
The denominator is maximized at $\lambda=1/2$, since
\begin{equation}\label{ch14:equation:caccioppoli_parameter_maximum}
\lambda(1-\lambda)\le\frac14,
\qquad
\left.\lambda(1-\lambda)\right|_{\lambda=1/2}=\frac14 .
\end{equation}
Therefore $L\le4D$, as asserted:
\begin{equation}\label{ch14:equation:caccioppoli_final_four_estimate}
L\le4D,
\end{equation}
which is exactly the asserted inequality. The choice $\lambda=1/2$ also explains the factors $\tfrac12$ and $2$ in the standard absorption step, while the preceding approximation ensures that no integration-by-parts or absorption operation is performed on an undefined integral.

The approximation argument for Lipschitz $\psi$ is local. On a compact smooth exhaustion domain containing $\operatorname{supp}\psi$, mollify $\psi$ in coordinate charts and glue the mollifications with a finite partition of unity. The resulting smooth functions $\psi_j$ have supports in one fixed compact set, satisfy $\psi_j\to\psi$ uniformly, and $\nabla\psi_j\to\nabla\psi$ in $L^2$ on that set. All integrands contain either $\psi_j^2$ or $|\nabla\psi_j|^2$ multiplied by smooth local quantities; consequently, dominated convergence allows passage to the limit. The cutoff profiles used later can therefore be inserted directly.

The Young parameter can be displayed explicitly. For every $\eta>0$, the following holds:
\[
2|\psi|\,|\nabla\psi|\,|du|\,|\nabla du|
\le\eta\psi^2|\nabla du|^2+\eta^{-1}|\nabla\psi|^2|du|^2 .
\]
After integration, the coefficient of $\int\psi^2|\nabla du|^2$ on the left is $1-\eta$. To make the two remaining coefficients as simple as possible while preserving a positive absorption factor, choose $\eta=1/2$. Then $1-\eta=1/2$ and $\eta^{-1}=2$; consequently, multiplying by $2$ yields exactly the constant $4$. The subtraction is legitimate because smoothness of $u$ and compact support of $\psi$ make all three integrals finite before any limiting procedure.
\end{proof}

\subsection{Bishop--Gromov Volume Comparison}\label{ch14:subsection:bishop_gromov_volume_comparison}

We use the following form of the result in \cite[Theorem~5.3]{ch12:BallmannRiccatiNotes}.
\begin{theorem}
\label{ch14:lemma:bishop_gromov_volume_upper_bound}
Let $(M^m,g)$ be a complete, boundaryless Riemannian manifold with $\operatorname{Ric}_M\ge0$, and let $\omega_m$ be the volume of the unit Euclidean $m$-ball. Then
\begin{equation}\label{ch14:equation:bishop_gromov_vol_ball_bound}
\operatorname{Vol}(B_t(o))\le\omega_m t^m\qquad(t>0).
\end{equation}
Moreover, $t^{-m}\operatorname{Vol}(B_t(o))$ is nonincreasing.
\end{theorem}

\begin{corollary}
\label{ch14:corollary:vol_area_estimates_bishop_gromov}
Let $(M^m,g)$ be a complete, boundaryless Riemannian manifold with $\operatorname{Ric}_M\ge0$. For every $R>0$ and $\gamma>1$, one has:
\begin{equation}\label{ch14:equation:cor2_volume_annulus_gamma_ball}
\operatorname{Vol}(B_{2R}\setminus B_R)\le\omega_m2^mR^m,
\qquad
\operatorname{Vol}(B_{R^\gamma})\le\omega_mR^{m\gamma}.
\end{equation}
If $A(r)=\mathcal H^{m-1}(\partial B_r)$ denotes spherical measure at a regular radius, then for almost every $r>0$, the following holds:
\[
A(r)\le|\mathbb S^{m-1}|r^{m-1},
\qquad
\operatorname{Vol}(B_R)=\int_0^R A(r)\,dr .
\]
These statements do not require or imply a two-sided estimate for the exponential Jacobian.
\end{corollary}
\begin{proof}
The two ball estimates follow by applying Theorem~\ref{ch14:lemma:bishop_gromov_volume_upper_bound} with $t=2R$ and $t=R^\gamma$, and by using $\operatorname{Vol}(B_{2R}\setminus B_R)\le\operatorname{Vol}(B_{2R})$. The coarea formula for the distance function yields $\operatorname{Vol}(B_R)=\int_0^RA(r)dr$ for every $R$, with $A(r)$ finite for almost every $r$. At a radius before the cut distance in each relevant direction, the spherical measure element is $\theta(r,\sigma)d\sigma$; hence the Jacobian bound $\theta\le r^{m-1}$ from Riccati comparison \cite[Theorem~5.1]{ch12:BallmannRiccatiNotes} yields $A(r)\le|\mathbb S^{m-1}|r^{m-1}$. After the cut distance, directions that have already ceased to be minimizing are excluded from the segment-domain parametrization. No reverse inequality between $\theta$ and $r^{m-1}$ is asserted.

For the first inequality, direct inclusion and Bishop--Gromov yield $\operatorname{Vol}(B_{2R}\setminus B_R)\le\operatorname{Vol}(B_{2R})\le\omega_m(2R)^m$; explicitly,
\[
\operatorname{Vol}(B_{2R}\setminus B_R)
\le\operatorname{Vol}(B_{2R})
\le\omega_m(2R)^m=\omega_m2^mR^m .
\]
The direct inclusion also avoids subtracting the two volume bounds. For the second, $t=R^\gamma$ yields $\omega_mt^m=\omega_mR^{m\gamma}$ directly. One may use $C_m=\omega_m2^m$ for both if a single constant is desired.

The coarea formula follows from $|\nabla r|=1$ almost everywhere. For a nonnegative measurable $F$, one has:
\[
\int_{B_R}F\,dV=\int_0^R\int_{\partial B_\rho}F\,d\mathcal H^{m-1}\,d\rho .
\]
Taking $F=1$ yields the volume slicing identity. At a regular radius in the segment domain, the same Jacobian estimate as in the ball proof yields
\[
A(\rho)=\int_{\{\sigma:c(\sigma)>\rho\}}\theta(\rho,\sigma)d\sigma
\le\int_{\{\sigma:c(\sigma)>\rho\}}\rho^{m-1}d\sigma
\le|\mathbb S^{m-1}|\rho^{m-1}.
\]
The set of directions is allowed to shrink with $\rho$; this is why a global assertion that every geodesic sphere is a smooth connected manifold is neither needed nor made.
\end{proof}

\begin{remark}
\label{ch14:remark:bishop_gromov_remark_no_poly_growth_assumption}
The estimate $\theta(r,\sigma)\le r^{m-1}$ controls a manifold integral by a Euclidean-weighted radial integral. It cannot also convert that radial integral back to a manifold integral when a smaller power of $\theta$ is needed. The latter step requires a lower Jacobian bound or a different divergence argument. This distinction is decisive for the manifold Hardy inequality and is retained throughout the weighted estimates.
\end{remark}

\subsection{Double-Layer Radial Smooth Cutoff Functions}\label{ch14:subsection:double_layer_radial_cutoff}

\begin{definition}
\label{ch14:definition:cutoff_eta_R}
Fix $\rho\in C^\infty(\mathbb R)$ with $0\le\rho\le1$, $\rho=1$ on $(-\infty,0]$, $\rho=0$ on $[1,\infty)$, and $-C_\rho\le\rho'\le0$. For $R>0$ define
\begin{equation}\label{ch14:equation:def_eta_R}
\eta_R(x)=\rho\left(\frac{r(x)-R}{R}\right).
\end{equation}
Then $\eta_R=1$ on $\overline B_R$, $\eta_R=0$ outside $B_{2R}$, and
\[
|\nabla\eta_R|\le C_\rho R^{-1}
\quad\text{almost everywhere},\qquad
\operatorname{supp}\nabla\eta_R\subset\overline B_{2R}\setminus B_R .
\]
It is a compactly supported Lipschitz test function, even when $r$ is not globally smooth.
\end{definition}

\begin{definition}
\label{ch14:definition:cutoff_zeta_R}
For $\gamma>1$ and $R$ large enough that $R^\gamma>2R$, define
\begin{equation}\label{ch14:equation:def_zeta_R}
\zeta_R(x)=\rho\left(\frac{r(x)-2R}{R^\gamma-2R}\right).
\end{equation}
Thus $\zeta_R=1$ on $\overline B_{2R}$, $\zeta_R=0$ outside $B_{R^\gamma}$, and
\[
|\nabla\zeta_R|\le C_\rho(R^\gamma-2R)^{-1}
\quad\text{almost everywhere},\qquad
\operatorname{supp}\nabla\zeta_R\subset\overline B_{R^\gamma}\setminus B_{2R}.
\]
The same Lipschitz interpretation as in Definition~\ref{ch14:definition:cutoff_eta_R} applies.
\end{definition}

\begin{definition}
\label{ch14:definition:double_layer_cutoff_Psi_R}
For $R^\gamma>2R$, the double-layer composite cutoff is
\begin{equation}\label{ch14:equation:def_Psi_R_product}
\Psi_R=\eta_R\zeta_R .
\end{equation}
It satisfies $0\le\Psi_R\le1$, $\Psi_R=1$ on $\overline B_R$, and $\operatorname{supp}\Psi_R\subset\overline B_{R^\gamma}$. The adjective ``zero-tail'' records that $\eta_R$, and hence $\Psi_R$, vanishes outside $B_{2R}$.
\end{definition}

\begin{lemma}
\label{ch14:lemma:double_layer_cutoff_properties}
For every admissible $R$,
\begin{enumerate}
\item $\nabla\Psi_R=\zeta_R\nabla\eta_R+\eta_R\nabla\zeta_R$ almost everywhere;
\item $\nabla\eta_R\,\nabla\zeta_R=0$ almost everywhere;
\item $\eta_R\nabla\zeta_R\equiv0$ and $\Psi_R=\eta_R$;
\item $\operatorname{supp}\Psi_R\subset\overline B_{2R}$, and consequently
\[
J_{2,R}:=\int_M\eta_R^2|\nabla\zeta_R|^2(1+r^2)^{-\delta}|\mathrm du|^2\,dV=0 .
\]
\end{enumerate}
\end{lemma}
\begin{proof}
The product rule for Lipschitz functions yields (1). The two gradient supports lie respectively in $\overline B_{2R}\setminus B_R$ and $\overline B_{R^\gamma}\setminus B_{2R}$; their possible common boundary has measure zero, which proves (2). More strongly, wherever $\nabla\zeta_R\ne0$, one has $2R<r<R^\gamma$. On that open annulus $\eta_R=0$; consequently, $\eta_R\nabla\zeta_R=0$. Substitution into the product formula yields
\[
\Psi_R=\eta_R\zeta_R=\eta_R
\]
because $\zeta_R=1$ wherever $\eta_R\ne0$. This proves (3), and (4) follows immediately. The identity is algebraic and contains no estimate of the energy in the annulus $\{2R<r<R^\gamma\}$.

The values can be checked interval by interval. If $r\le R$, then $\eta_R=1$ and $\zeta_R=1$; consequently, $\Psi_R=1$. If $R<r<2R$, then $\zeta_R=1$ and $\Psi_R=\eta_R$. If $2R\le r<R^\gamma$, then $\eta_R=0$; consequently, $\Psi_R=0$ even though $\zeta_R$ may be strictly positive. If $r\ge R^\gamma$, both factors are zero. Thus in fact
\[
\Psi_R(x)=
\begin{cases}
1,&r\le R,\\
\rho((r-R)/R),&R<r<2R,\\
0,&r\ge2R .
\end{cases}
\]
This piecewise formula proves $\Psi_R=\eta_R$ without appealing only to an integral identity.

For the gradient statement, suppose $\nabla\zeta_R$ exists and is nonzero at $x$. The outer profile can change only when $0<(r(x)-2R)/(R^\gamma-2R)<1$, which yields $2R<r(x)<R^\gamma$. On that entire open annulus $\eta_R=0$. Hence the pointwise product $\eta_R\nabla\zeta_R$ is zero wherever it is defined. At remaining points it is zero either because $\eta_R=0$ or because $\nabla\zeta_R=0$. This proves the identity almost everywhere and hence $J_{2,R}=0$ for every locally integrable energy density.
An explicit admissible profile removes any ambiguity about the existence and derivative bound of $\rho$. Define $h(s)=e^{-1/s}$ for $s>0$ and $h(s)=0$ for $s\le0$, and put
\[
I_0:=\int_0^1h(u)h(1-u)\,du>0,
\qquad
\rho(s):=1-\frac1{I_0}\int_0^{\min\{\max\{s,0\},1\}}h(u)h(1-u)\,du .
\]
For $s\le0$ the integral is zero; consequently, $\rho(s)=1$; for $s\ge1$ it equals $I_0$; consequently, $\rho(s)=0$. For $0<s<1$, the following holds:
\[
\rho'(s)=-\frac{h(s)h(1-s)}{I_0}<0 .
\]
Since $h$ and all its derivatives vanish as $s\downarrow0$, and $h(1-s)$ and all its derivatives vanish as $s\uparrow1$, the one-sided derivatives of every order agree with the constant values outside $(0,1)$. Thus $\rho\in C^\infty(\mathbb R)$ and one may take
\[
C_\rho:=\frac1{I_0}\sup_{0\le s\le1}h(s)h(1-s)<+\infty .
\]

The distance $r$ is $1$-Lipschitz on $M$, although it need not be smooth on the cut locus. Composition with the smooth profile therefore yields Lipschitz functions, and the chain rule holds almost everywhere:
\[
\nabla\eta_R
=R^{-1}\rho'\left(\frac{r-R}{R}\right)\nabla r,
\]
\[
\nabla\zeta_R
=(R^\gamma-2R)^{-1}
\rho'\left(\frac{r-2R}{R^\gamma-2R}\right)\nabla r .
\]
Their pointwise inner product can consequently be computed rather than estimated only by support inclusions:
\[
\begin{aligned}
\langle\nabla\eta_R,\nabla\zeta_R\rangle
={}&R^{-1}(R^\gamma-2R)^{-1}
\rho'\left(\frac{r-R}{R}\right)
\rho'\left(\frac{r-2R}{R^\gamma-2R}\right)|\nabla r|^2 .
\end{aligned}
\]
If the first profile derivative is nonzero, then $R<r<2R$. The second argument is then negative; consequently, the second profile derivative is zero. If the second derivative is nonzero, then $2R<r<R^\gamma$, and the first argument is greater than $1$; consequently, the first profile derivative is zero. Hence the displayed product is zero at every point where both derivatives exist. Since $|\nabla r|=1$ almost everywhere, these formulas also give exactly the support and $C_\rho$ derivative bounds stated in the definitions.

For each fixed $x$, $\Psi_R(x)=1$ whenever $R>r(x)$, because then both profiles equal one. This eventual-value property is what is used later in Fatou's lemma. No monotonicity of the numerical function $R\mapsto\Psi_R(x)$ is asserted or needed.

The product rule and the separation of the two radial transitions give
\begin{equation}\label{ch14:equation:double_layer_gradient_square_exact}
\begin{aligned}
|\nabla\Psi_R|^2
&=\zeta_R^2|\nabla\eta_R|^2+\eta_R^2|\nabla\zeta_R|^2
+2\eta_R\zeta_R\langle\nabla\eta_R,\nabla\zeta_R\rangle\\
&=\zeta_R^2|\nabla\eta_R|^2+\eta_R^2|\nabla\zeta_R|^2
=|\nabla\eta_R|^2 .
\end{aligned}
\end{equation}
Indeed, $\eta_R=0$ wherever $\nabla\zeta_R\ne0$, and $\zeta_R=1$ wherever $\nabla\eta_R\ne0$. When $R^\gamma-2R\ge R^\gamma/2$, the chain-rule formula above also yields
\begin{equation}\label{ch14:equation:double_layer_outer_gradient_exact}
|\nabla\zeta_R|
\le C_\rho(R^\gamma-2R)^{-1}
\le2C_\rho R^{-\gamma}
\qquad\text{almost everywhere}.
\end{equation}
This gradient bound is separate from the vanishing of $\eta_R\nabla\zeta_R$.
\end{proof}

\begin{remark}
\label{ch14:remark:double_layer_cutoff_gradient_remark}
The separated-support identity removes the mixed gradient term, but the surviving integral is supported near $R$ and still requires an energy estimate. Vanishing of the product $\eta_R\nabla\zeta_R$ is therefore not an outer-annulus decay assertion.
\end{remark}

\subsection{Weighted Lebesgue--Sobolev Spaces}\label{ch14:subsection:weighted_lebesgue_sobolev_spaces}

These weighted spaces provide the functional setting for the tail estimates that follow.

\begin{definition}
\label{ch14:definition:weighted_l2_h1_spaces}
For $\delta\ge0$, let $w_\delta=(1+r^2)^{-\delta}$. Define $L^2_\delta(M)$ as the Hilbert space of equivalence classes of measurable functions for which
\[
\|f\|_{L^2_\delta}^2:=\int_Mf^2w_\delta\,dV<+\infty .
\]
The space $H^1_\delta(M)$ consists of those $f\in L^2_\delta(M)$ whose distributional gradient also belongs to $L^2_\delta(M)$, with squared norm $\|f\|_{L^2_\delta}^2+\|\nabla f\|_{L^2_\delta}^2$. Compactly supported Lipschitz functions are used as test functions; their gradients exist almost everywhere by Rademacher's theorem.
\end{definition}

\begin{remark}
\label{ch14:remark:weighted_space_functional_framework_remark}
Weighted spaces are used to quantitatively characterize the decay order of integrals at infinity, and provide a standard functional framework for the exponent balance criterion.
\end{remark}

\subsection{Technical Preliminary Estimates}\label{ch14:subsection:technical_preliminary_estimates}

In this subsection we collect several technical estimates that will be used repeatedly in the subsequent sections. They are derived from the curvature and harmonicity assumptions; local energy minimality enters only in the arguments that require the minimizing property.

\begin{lemma}
\label{ch14:lemma:kato_inequality_harmonic_map}
For any smooth map $u:M\to N$, one has:
\begin{equation}\label{ch14:equation:kato_inequality_harmonic}
|\nabla|\mathrm du||\le|\nabla\mathrm du|
\end{equation}
almost everywhere.
\end{lemma}
\begin{proof}
On the open set $\{du\ne0\}$, let $X$ be a tangent vector. Differentiating $|du|^2$ yields
\begin{equation}\label{ch14:equation:kato_directional_identity}
2|du|\,X|du|
=X\langle du,du\rangle
=2\langle\nabla_Xdu,du\rangle .
\end{equation}
Cauchy--Schwarz therefore yields
\begin{equation}\label{ch14:equation:kato_directional_estimate}
|X|du||
=\frac{|\langle\nabla_Xdu,du\rangle|}{|du|}
\le|\nabla_Xdu|
\le|X|\,|\nabla du| .
\end{equation}
Taking the supremum over unit vectors $X$ proves \eqref{ch14:equation:kato_inequality_harmonic} on $\{du\ne0\}$.

It remains to treat $Z:=\{du=0\}$. In local orthonormal frames, apply the standard measure-theoretic fact that a differentiable scalar function has zero derivative almost everywhere on any of its level sets to every component of $du$. This yields $\nabla du=0$ almost everywhere on $Z$. At such a point $x$, smoothness of $du$ in normal coordinates implies
\begin{equation}\label{ch14:equation:kato_zero_set_little_o}
du(\exp_x X)=o(|X|),
\qquad |du(\exp_x X)|=o(|X|)
\qquad(X\to0).
\end{equation}
Consequently $|du|$ is differentiable at $x$ with zero derivative, and \eqref{ch14:equation:kato_inequality_harmonic} holds there. Combining the two sets proves the estimate almost everywhere.
\end{proof}
\begin{remark}\label{ch14:remark:kato_general_constant_scope}
The general constant in \eqref{ch14:equation:kato_inequality_harmonic} is $1$. The refined factor in \cite[Proposition~2.3]{ch12:LinWangStable2006} applies specifically to nonconstant harmonic maps between round spheres and is not a consequence of harmonicity on a general domain.
\end{remark}

\begin{lemma}
\label{ch14:lemma:caccioppoli_estimate}
Assume $\operatorname{Ric}_M\ge0$ and $K_N\le0$, and let $u$ be smooth harmonic. If $0<\rho<R$, then
\begin{equation}\label{ch14:equation:caccioppoli}
\int_{B_\rho(x_0)}|\nabla\mathrm{d}u|^2\mathrm{d}V
\le\frac{4C_\rho^2}{(R-\rho)^2}\int_{B_R(x_0)}|\mathrm{d}u|^2\mathrm{d}V .
\end{equation}
Here $C_\rho$ is the Lipschitz constant of the fixed one-dimensional cutoff profile.
\end{lemma}
\begin{proof}
Let $d(x)=d_g(x_0,x)$ and define
\begin{equation}\label{ch14:equation:caccioppoli_cutoff_definition_detailed}
s(x)=\frac{d(x)-\rho}{R-\rho},
\qquad
\eta(x)=\rho_0(s(x)),
\end{equation}
where $\rho_0$ equals $1$ on $(-\infty,0]$, equals $0$ on $[1,\infty)$, and satisfies $|\rho_0'|\le C_\rho$. The radial regimes are
\begin{equation}\label{ch14:equation:caccioppoli_cutoff_regimes}
d(x)\le\rho\Longrightarrow\eta(x)=1,
\qquad
d(x)\ge R\Longrightarrow\eta(x)=0,
\end{equation}
and $\nabla\eta$ can be nonzero only in the transition annulus $\{\rho<d<R\}$. Since $|\nabla d|=1$ almost everywhere on that annulus, the chain rule yields
\begin{equation}\label{ch14:equation:caccioppoli_cutoff_gradient_detailed}
\nabla\eta(x)
=\frac{\rho_0'(s(x))}{R-\rho}\nabla d(x),
\qquad
|\nabla\eta(x)|\le\frac{C_\rho}{R-\rho}
\quad\text{almost everywhere}.
\end{equation}
Thus $\eta$ is Lipschitz and compactly supported in $\overline B_R(x_0)$. Applying Corollary~\ref{ch14:corollary:integral_estimate_nabla_du_norm_sq} and enlarging the last integral by nonnegativity yield
\begin{equation}\label{ch14:equation:caccioppoli_final_chain_detailed}
\begin{aligned}
\int_{B_\rho(x_0)}|\nabla\mathrm du|^2dV
&\le\int_M\eta^2|\nabla\mathrm du|^2dV\\
&\le4\int_M|\nabla\eta|^2|\mathrm du|^2dV\\
&\le\frac{4C_\rho^2}{(R-\rho)^2}
\int_{\operatorname{supp}\nabla\eta}|\mathrm du|^2dV\\
&\le\frac{4C_\rho^2}{(R-\rho)^2}
\int_{B_R(x_0)}|\mathrm du|^2dV .
\end{aligned}
\end{equation}
This is the desired estimate. The scale factor $(R-\rho)^{-2}$ comes only from the explicit derivative in \eqref{ch14:equation:caccioppoli_cutoff_gradient_detailed}, and the constant $4C_\rho^2$ is independent of $R$ and $\rho$.

Let $\rho_0$ be the fixed profile used above; consequently, $\rho_0(s)=1$ for $s\le0$ and $\rho_0(s)=0$ for $s\ge1$. The actual transition in $\eta$ occurs when
\[
0<\frac{d(x_0,x)-\rho}{R-\rho}<1,
\]
which is equivalent to $\rho<d(x_0,x)<R$. Thus $\eta=1$ on $\overline B_\rho(x_0)$ and $\eta=0$ outside $B_R(x_0)$. The chain rule yields
\[
\nabla\eta=\frac1{R-\rho}\rho_0'\left(\frac{d(x_0,x)-\rho}{R-\rho}\right)\nabla d(x_0,\cdot)
\]
almost everywhere, and $|\nabla d(x_0,\cdot)|=1$ yields the stated Lipschitz bound.

Applying these set inclusions separately to the two sides yields
\[
\int_M\eta^2|\nabla du|^2dV
\ge\int_{B_\rho(x_0)}|\nabla du|^2dV
\]
and
\[
4\int_M|\nabla\eta|^2|du|^2dV
\le\frac{4C_\rho^2}{(R-\rho)^2}
\int_{B_R(x_0)\setminus B_\rho(x_0)}|du|^2dV .
\]
Enlarging the last integral from the annulus to $B_R(x_0)$ is valid because the integrand is nonnegative. This also displays the slightly stronger annular form if it is needed later.
\end{proof}

We use the following form of the result in \cite[Theorem~4.1]{ch06:BergerDallAraSon2020}.
\begin{theorem}
\label{ch14:lemma:mean_value_energy_density}
Let $(M^m,g)$ be a complete, boundaryless Riemannian manifold with $\operatorname{Ric}_M\ge0$, let $(N,h)$ have $K_N\le0$, and let $u:M\to N$ be a smooth harmonic map. Then there is a constant $C_m$, depending only on $m$ and the fixed shrink parameters, such that for every $x_0\in M$ and every $R>0$,
\begin{equation}\label{ch14:equation:mean_value_energy}
e(u)(x_0)\le\frac{C_m}{\operatorname{Vol}B_R(x_0)}\int_{B_R(x_0)}e(u)\,\mathrm{d}V .
\end{equation}
If, in addition, $\operatorname{Vol}B_R(x_0)\ge\nu R^m$, then
\begin{equation}\label{ch14:equation:mean_value_energy_noncollapsed}
e(u)(x_0)\le\frac{C_m}{\nu R^m}\int_{B_R(x_0)}e(u)\,\mathrm{d}V .
\end{equation}
\end{theorem}

\begin{remark}
\label{ch14:remark:preliminary_estimates_use}
The mean value input is normalized by the actual ball volume \cite[Theorem~4.1]{ch06:BergerDallAraSon2020}. Kato and Caccioppoli provide local second-derivative control, while the mean value inequality controls pointwise energy by a local average. These estimates do not supply an a priori growth exponent or higher-order compactness for $u_R/R$; such conclusions require additional hypotheses at their points of use.
\end{remark}

\subsection{Curvature Signs Used in the Integral Estimates}\label{ch14:subsection:curvature_signs_integral}

The second variation is evaluated only on the support of the variation. In the Bochner identity, the target term is summed over planar areas. Under $K_N\le0$ and $\operatorname{Ric}_M\ge0$, these conventions give $\Delta e(u)\ge|\nabla\mathrm du|^2$. The same tensor contraction also yields $|\nabla e(u)|\le|du|\,|\nabla\mathrm du|$, which is the form used in the Caccioppoli proof.

\section{Weighted Hardy Inequality and Weighted Stability Estimates}\label{ch14:section:weighted_hardy_stability_estimates}

\subsection{Weighted Hardy Inequality on Complete Manifolds with \texorpdfstring{$\mathrm{Ric}\ge0$}{Ric >= 0}}\label{ch14:subsection:weighted_hardy_inequality_ric_nonneg}

\begin{lemma}
\label{ch14:lemma:weighted_hardy_inequality_ric_nonneg}
Let $R_0>0$ and $\alpha>1$. If $f\in C^1([R_0,\infty))$ vanishes for all sufficiently large $r$, then
\begin{equation}\label{ch14:equation:weighted_hardy_inequality_main}
\int_{R_0}^{\infty}f(r)^2r^{\alpha-2}dr
\le\frac4{(\alpha-1)^2}\int_{R_0}^{\infty}|f'(r)|^2r^\alpha dr .
\end{equation}
The same estimate holds for locally absolutely continuous $f$ with $f(r)\to0$ as $r\to\infty$ whenever the right-hand side is finite.

On a noncompact manifold, let $c(\sigma)\in(0,\infty]$ denote the cut distance in the direction $\sigma\in\mathbb S^{m-1}$, and set
\[
\mathcal S_2:=\{\exp_o(r\sigma):\sigma\in\mathbb S^{m-1},\ 2\le r<c(\sigma)\},
\qquad
\mathbb S_2:=\{\sigma\in\mathbb S^{m-1}:c(\sigma)>2\}.
\]
A radial estimate requires an additional two-sided measure hypothesis. Suppose that, for every $r\ge2$ with $r<c(\sigma)$, one has:
\begin{equation}\label{ch14:equation:two_sided_jacobian_hardy}
c_*\,r^{m-1}\le\theta(r,\sigma)\le C_*\,r^{m-1},
\qquad 0<c_*\le C_*<\infty .
\end{equation}
Let $a:=m-2\delta-2>0$. For compactly supported Lipschitz $\psi$, define the cut-boundary term by
\[
\mathcal C_2(\psi):=
\int_{\{\sigma:2<c(\sigma)<\infty\}}
\psi(\exp_o(c(\sigma)\sigma))^2
 c(\sigma)^{-2\delta-1}\theta(c(\sigma),\sigma)\,d\sigma ,
\]
where the values at $c(\sigma)$ are limits from the segment domain. Then
\[
\begin{aligned}
\int_{r\ge2}\frac{\psi^2}{r^{2\delta+2}}dV
\le{}&\frac{4C_*}{c_*a^2}
\int_{r\ge2}\frac{|\nabla\psi|^2}{r^{2\delta}}dV
+\frac{2C_*}{c_*a}\mathcal C_2(\psi).
\end{aligned}
\]
In particular, $\mathcal C_2(\psi)=0$ if every direction has $c(\sigma)=\infty$, or if $\psi$ vanishes at every finite cut endpoint; in either case the boundary-free estimate holds. After comparing $r^2$ with $1+r^2$ and adding the integral on $B_2$, there is $C_H=C_H(m,\delta,C_*/c_*)$ such that
\[
\begin{aligned}
\int_M\psi^2(1+r^2)^{-\delta-1}dV
\le{}& C_H\int_M|\nabla\psi|^2(1+r^2)^{-\delta}dV\\
&+C_H\int_{B_2}\psi^2(1+r^2)^{-\delta}dV
+C_H\mathcal C_2(\psi).
\end{aligned}
\]
\end{lemma}
\begin{proof}
Set $L_S=\int_{R_0}^Sf^2r^{\alpha-2}dr$ and $D_S=\int_{R_0}^S(f')^2r^\alpha dr$, together with $D=\int_{R_0}^{\infty}(f')^2r^\alpha dr$; namely,
\[
L_S=\int_{R_0}^Sf^2r^{\alpha-2}dr,
\qquad D_S=\int_{R_0}^S(f')^2r^\alpha dr,
\qquad D=\int_{R_0}^{\infty}(f')^2r^\alpha dr .
\]
If $D=+\infty$, the desired inequality is immediate; consequently, assume $D<+\infty$. Since $f(r)\to0$ and $\alpha>1$, the Cauchy--Schwarz inequality yields the absolutely convergent representation $f(r)=-\int_r^\infty f'(s)ds$ and
\[
\begin{aligned}
f(r)^2r^{\alpha-1}
&\le r^{\alpha-1}\left(\int_r^\infty(f'(s))^2s^\alpha ds\right)
\left(\int_r^\infty s^{-\alpha}ds\right)\\
&=\frac1{\alpha-1}\int_r^\infty(f'(s))^2s^\alpha ds
\longrightarrow0 .
\end{aligned}
\]
For compactly supported $f$, the same boundary value vanishes identically beyond the support. Integration by parts on the finite interval yields
\[
(\alpha-1)L_S+2\int_{R_0}^Sff'r^{\alpha-1}dr
=f(S)^2S^{\alpha-1}-f(R_0)^2R_0^{\alpha-1}.
\]
Cauchy--Schwarz on this finite interval yields $2|\int_{R_0}^Sff'r^{\alpha-1}dr|\le2L_S^{1/2}D_S^{1/2}$, or explicitly,
\[
2\left|\int_{R_0}^Sff'r^{\alpha-1}dr\right|
\le2L_S^{1/2}D_S^{1/2}.
\]
Consequently, $(\alpha-1)L_S\le f(S)^2S^{\alpha-1}+2L_S^{1/2}D^{1/2}$:
\[
(\alpha-1)L_S
\le f(S)^2S^{\alpha-1}+2L_S^{1/2}D^{1/2}.
\]
If $L_S\to+\infty$, division by $L_S$ would give
\[
\alpha-1
\le\frac{f(S)^2S^{\alpha-1}}{L_S}
+\frac{2D^{1/2}}{L_S^{1/2}}\longrightarrow0,
\]
a contradiction. Hence $L=\lim_{S\to\infty}L_S<+\infty$. Cauchy--Schwarz now also shows that $ff'r^{\alpha-1}$ is absolutely integrable on $[R_0,\infty)$. Taking $S\to\infty$ in the finite-interval identity therefore yields
\[
(\alpha-1)L+2\int_{R_0}^{\infty}ff'r^{\alpha-1}dr
=-f(R_0)^2R_0^{\alpha-1}\le0 .
\]
Thus $(\alpha-1)L\le-2\int_{R_0}^{\infty}ff'r^{\alpha-1}dr\le2L^{1/2}D^{1/2}$:
\[
(\alpha-1)L
\le-2\int_{R_0}^{\infty}ff'r^{\alpha-1}dr
\le2L^{1/2}D^{1/2}.
\]
If $L>0$, divide by $L^{1/2}$ and square to obtain $L\le4(\alpha-1)^{-2}D$; if $L=0$, the estimate is immediate. This establishes the sharp one-dimensional constant and shows exactly why the outer boundary condition is required.

For the manifold assertion, only directions in $\mathbb S_2$ contribute to $\mathcal S_2$; directions with $c(\sigma)\le2$ have empty radial intersection with $\{r\ge2\}$ and are excluded before any one-dimensional integral is formed. Fix $\sigma\in\mathbb S_2$ and write $f_\sigma(r)=\psi(\exp_o(r\sigma))$. On the radial interval $2\le r<c(\sigma)$, set $\alpha=a+1=m-2\delta-1>1$ and
\[
L_\sigma=\int_2^{c(\sigma)}f_\sigma^2r^{\alpha-2}dr,
\qquad
D_\sigma=\int_2^{c(\sigma)}(f_\sigma')^2r^\alpha dr .
\]
If $c(\sigma)<\infty$, integration by parts on every $[2,S]$ with $S<c(\sigma)$ and then letting $S\uparrow c(\sigma)$ yields
\[
aL_\sigma+2\int_2^{c(\sigma)}f_\sigma f_\sigma'r^{\alpha-1}dr
=f_\sigma(c)^2c^a-f_\sigma(2)^22^a .
\]
Dropping $-f_\sigma(2)^22^a\le0$ and applying Cauchy--Schwarz yield $aL_\sigma\le2L_\sigma^{1/2}D_\sigma^{1/2}+f_\sigma(c)^2c^a$, or explicitly,
\[
aL_\sigma\le2L_\sigma^{1/2}D_\sigma^{1/2}+f_\sigma(c)^2c^a .
\]
Young's inequality yields $2L_\sigma^{1/2}D_\sigma^{1/2}\le\frac a2L_\sigma+\frac2aD_\sigma$, namely
\[
2L_\sigma^{1/2}D_\sigma^{1/2}
\le\frac a2L_\sigma+\frac2aD_\sigma
\]
therefore yields the finite-cut estimate $L_\sigma\le4a^{-2}D_\sigma+2a^{-1}f_\sigma(c)^2c^a$, written as
\[
L_\sigma\le\frac4{a^2}D_\sigma+\frac2a f_\sigma(c)^2c^a .
\]
If $c(\sigma)=\infty$, compact support yields $f_\sigma(r)=0$ for all large $r$. The boundary limit proved in the first part consequently replaces $f_\sigma(c)^2c^a$ by zero, and the same estimate holds without a cut term. Thus both cases can be written in one formula.

Now multiply by $C_*$ and integrate in $\sigma$. The Jacobian upper bound and the exponent identity
\[
-2\delta-2+m-1=m-2\delta-3=\alpha-2
\]
give $\int_{r\ge2}\psi^2r^{-2\delta-2}dV\le C_*\int_{\mathbb S_2}L_\sigma\,d\sigma$, namely
\[
\int_{r\ge2}\psi^2r^{-2\delta-2}dV
\le C_*\int_{\mathbb S_2}L_\sigma\,d\sigma .
\]
For the derivative term, $|\partial_r\psi|\le|\nabla\psi|$ and the Jacobian lower bound imply
\[
\begin{aligned}
\int_{\mathbb S_2}D_\sigma\,d\sigma
&\le\int_{\mathbb S_2}\int_2^{c(\sigma)}
|\nabla\psi|^2r^{m-2\delta-1}dr\,d\sigma\\
&\le c_*^{-1}\int_{r\ge2}|\nabla\psi|^2r^{-2\delta}dV ,
\end{aligned}
\]
because $m-2\delta-1=m-1-2\delta$. At a finite cut endpoint, the lower Jacobian bound also yields
\[
c^{-2\delta-1}\theta(c,\sigma)
\ge c_*c^{m-2\delta-2}=c_*c^a .
\]
Consequently, $C_*\int f_\sigma(c)^2c^a\,d\sigma\le(C_*/c_*)\mathcal C_2(\psi)$:
\[
C_*\int_{\{\sigma:2<c(\sigma)<\infty\}}
 f_\sigma(c)^2c^a\,d\sigma
\le\frac{C_*}{c_*}\mathcal C_2(\psi).
\]
Combining the three displays yields $\int_{r\ge2}\psi^2r^{-2\delta-2}dV\le\frac{4C_*}{c_*a^2}\int_{r\ge2}|\nabla\psi|^2r^{-2\delta}dV+\frac{2C_*}{c_*a}\mathcal C_2(\psi)$, namely
Here the two coefficients are $4C_*/(c_*a^2)$ and $2C_*/(c_*a)$, respectively:
\[
\int_{r\ge2}\psi^2r^{-2\delta-2}dV
\le\frac{4C_*}{c_*a^2}
\int_{r\ge2}|\nabla\psi|^2r^{-2\delta}dV
+\frac{2C_*}{c_*a}\mathcal C_2(\psi).
\]
If there are no finite cut endpoints, or if $\psi$ vanishes at all of them, then $\mathcal C_2(\psi)=0$ by definition.

It remains to convert the singular radial weights to $w_\delta$. For $r\ge2$, the following holds:
\[
(1+r^2)^{-\delta-1}\le r^{-2\delta-2},
\qquad
r^{-2\delta}=\left(1+\frac1{r^2}\right)^\delta(1+r^2)^{-\delta}
\le\left(\frac54\right)^\delta(1+r^2)^{-\delta}.
\]
On $B_2$, $(1+r^2)^{-\delta-1}\le(1+r^2)^{-\delta}$. Hence one may take the explicit constant
\[
C_H:=1+\frac{4C_*}{c_*a^2}\left(\frac54\right)^\delta
+\frac{2C_*}{c_*a},
\]
and add the local $B_2$ integral and $\mathcal C_2(\psi)$ to obtain the last inequality in the statement. A compact manifold with $\psi=1$ shows why an unrestricted inequality with zero gradient and no local or boundary term cannot hold. More generally, nonnegative Ricci curvature supplies only the upper Jacobian comparison, while the lower bound and the finite cut boundary must be treated as independent inputs.

For the one-dimensional computation, introduce a finite upper limit $S$ before letting $S\to\infty$. Then
\[
\int_{R_0}^S(f^2r^{\alpha-1})'dr
=f(S)^2S^{\alpha-1}-f(R_0)^2R_0^{\alpha-1}.
\]
Under compact support, the first boundary value is zero for large $S$. More generally, the finite right-hand energy and $f(S)\to0$ imply, by the Cauchy--Schwarz estimate proved above, that $f(S)^2S^{\alpha-1}\le(\alpha-1)^{-1}\int_S^\infty(f')^2r^\alpha dr\to0$. Expanding the derivative yields
\[
(\alpha-1)\int_{R_0}^Sf^2r^{\alpha-2}dr
+2\int_{R_0}^Sff'r^{\alpha-1}dr
=f(S)^2S^{\alpha-1}-f(R_0)^2R_0^{\alpha-1}.
\]
Thus, after taking the limit, $(\alpha-1)L+2\int_{R_0}^{\infty}ff'r^{\alpha-1}dr=-f(R_0)^2R_0^{\alpha-1}\le0$:
\[
(\alpha-1)L+2\int_{R_0}^{\infty}ff'r^{\alpha-1}dr
=-f(R_0)^2R_0^{\alpha-1}\le0 .
\]
This equation simultaneously explains why no inner zero boundary condition is needed and why the sign $\alpha-1>0$ is essential. Cauchy--Schwarz is applied to the functions $fr^{(\alpha-2)/2}$ and $f'r^{\alpha/2}$, whose product is $ff'r^{\alpha-1}$. Therefore the second factor is exactly $D^{1/2}$, with no missing radial power.

For the angular integration, write $q=m-2\delta$ and hence $\alpha=q-1$ and $a=\alpha-1=q-2$. The three weights are related by
\[
r^{-2\delta-2}r^{m-1}=r^{q-2}=r^{\alpha-2},
\qquad
r^{\alpha}=r^q=r^{-2\delta}r^{m-1}.
\]
On the left, $\theta\le C_*r^{m-1}$ therefore produces $C_*r^{\alpha-2}$. On the derivative side, $\theta\ge c_*r^{m-1}$ yields
\[
r^\alpha=r^{-2\delta}r^{m-1}
\le c_*^{-1}r^{-2\delta}\theta .
\]
At a finite cut endpoint, the same lower bound yields $c^{-2\delta-1}\theta(c,\sigma)\ge c_*c^{q-2}=c_*c^a$, or explicitly,
\[
c^{-2\delta-1}\theta(c,\sigma)
\ge c_*c^{q-2}=c_*c^a .
\]
These are the two places where the lower Jacobian bound enters: once for the radial derivative and once for the cut boundary. The radial component estimate $|\partial_r\psi|\le|\nabla\psi|$ preserves the direction of the derivative inequality. No integration beyond $c(\sigma)$ is used.
\end{proof}
\begin{remark}
Nonnegative Ricci curvature supplies only the upper Jacobian comparison in \eqref{ch14:equation:two_sided_jacobian_hardy}. The lower bound, the treatment of finite cut endpoints, and the additional condition $\mathcal C_2=0$ used in boundary-free applications are independent hypotheses and are not consequences of volume comparison.
\end{remark}

\subsection{Weighted Stability Integral Estimates}\label{ch14:subsection:weighted_stability_integral_estimates}

\begin{lemma}
\label{ch14:lemma:weighted_stability_estimate_lem6}
Assume $\operatorname{Ric}_M\ge0$, $K_N\le0$, let $u:M\to N$ be smooth harmonic, and assume that the boundary-free manifold Hardy conclusion of Lemma~\ref{ch14:lemma:weighted_hardy_inequality_ric_nonneg} holds with constant $C_H$ and $\mathcal C_2(\chi)=0$ for every compactly supported Lipschitz $\chi$. Let $\delta>0$ satisfy $4\delta^2C_H<1$. For every $\eta\in(0,1)$ and $\kappa,\tau>0$ satisfying
\[
\Theta_{\eta,\kappa,\tau}:=
\frac{(1+\kappa^{-1})(1+\tau^{-1})}{\eta(1-\eta)}\delta^2C_H<1,
\]
there are constants $C_1,C_2$, depending only on $\delta,C_H,\eta,\kappa,\tau$, such that for every compactly supported Lipschitz $\phi$, one has:
\begin{equation}\label{ch14:equation:weighted_stability_estimate_main}
\int_M\phi^2w_\delta|\nabla\mathrm du|^2dV
\le C_1\int_M|\nabla\phi|^2w_\delta|\mathrm du|^2dV
+C_2\int_{B_2}\phi^2w_\delta|\mathrm du|^2dV ,
\end{equation}
where $w_\delta=(1+r^2)^{-\delta}$ and the constants may be taken to be
\begin{equation}\label{ch14:equation:weighted_stability_explicit_constants}
\begin{aligned}
C_1&=\frac{(1+\kappa)+(1+\kappa^{-1})(1+\tau)\delta^2C_H}
{\eta(1-\eta)(1-\Theta_{\eta,\kappa,\tau})},\\
C_2&=\frac{(1+\kappa^{-1})\delta^2C_H}
{\eta(1-\eta)(1-\Theta_{\eta,\kappa,\tau})}.
\end{aligned}
\end{equation} Such parameters exist, for example by taking $\eta=1/2$ and $\kappa,\tau$ sufficiently large. In particular, if $16\delta^2C_H<1$, the choice $\eta=1/2$ and $\kappa=\tau=1$ yields
\[
C_1=\frac{8+16\delta^2C_H}{1-16\delta^2C_H},
\qquad
C_2=\frac{8\delta^2C_H}{1-16\delta^2C_H}.
\]
\end{lemma}
\begin{proof}
Write $w=w_\delta$ and first retain the Young parameter in the Caccioppoli step. For a compactly supported Lipschitz $\psi$, put
\[
\mathcal L(\psi)=\int_M\psi^2|\nabla\mathrm du|^2dV,
\qquad
\mathcal D(\psi)=\int_M|\nabla\psi|^2|\mathrm du|^2dV .
\]
The integration-by-parts estimate in Corollary~\ref{ch14:corollary:integral_estimate_nabla_du_norm_sq}, with Young parameter $\eta\in(0,1)$ left free, reads
\[
\mathcal L(\psi)\le\eta\mathcal L(\psi)+\eta^{-1}\mathcal D(\psi),
\qquad\text{and hence}\qquad
\mathcal L(\psi)\le\frac1{\eta(1-\eta)}\mathcal D(\psi).
\]
Apply this to $\psi=\phi w^{1/2}$. For every $\kappa>0$, the product rule and Young's inequality give the pointwise estimate
\[
\begin{aligned}
|\nabla(\phi w^{1/2})|^2
&\le(1+\kappa)w|\nabla\phi|^2
+(1+\kappa^{-1})\phi^2|\nabla w^{1/2}|^2\\
&\le(1+\kappa)w|\nabla\phi|^2
+(1+\kappa^{-1})\delta^2\phi^2(1+r^2)^{-\delta-1},
\end{aligned}
\]
where the last line uses
\[
|\nabla w^{1/2}|^2
=\delta^2r^2(1+r^2)^{-2}w
\le\delta^2(1+r^2)^{-\delta-1}.
\]
Consequently, with
\[
\mathcal L=\int_M\phi^2w|\nabla\mathrm du|^2dV,
\quad
\mathcal A=\int_Mw|\nabla\phi|^2|\mathrm du|^2dV,
\quad
\mathcal H=\int_M\phi^2(1+r^2)^{-\delta-1}|\mathrm du|^2dV,
\]
we obtain
\[
\mathcal L\le\frac{1+\kappa}{\eta(1-\eta)}\mathcal A
+\frac{(1+\kappa^{-1})\delta^2}{\eta(1-\eta)}\mathcal H .
\]

Next apply the boundary-free manifold Hardy inequality to $f=\phi|\mathrm du|$. Its cut term vanishes by hypothesis. For every $\tau>0$, the product rule and Lemma~\ref{ch14:lemma:kato_inequality_harmonic_map} give
\[
\begin{aligned}
|\nabla f|^2
&\le(1+\tau)|\nabla\phi|^2|\mathrm du|^2
+(1+\tau^{-1})\phi^2|\nabla|\mathrm du||^2\\
&\le(1+\tau)|\nabla\phi|^2|\mathrm du|^2
+(1+\tau^{-1})\phi^2|\nabla\mathrm du|^2 .
\end{aligned}
\]
Writing $L_2=\int_{B_2}\phi^2w|\mathrm du|^2dV$, Hardy therefore yields
\[
\mathcal H\le C_H(1+\tau)\mathcal A
+C_H(1+\tau^{-1})\mathcal L+C_HL_2 .
\]
Substitution into the preceding estimate yields, after collecting the coefficient of $\mathcal L$, the following:
\[
\begin{aligned}
(1-\Theta_{\eta,\kappa,\tau})\mathcal L
\le{}&\left[\frac{1+\kappa}{\eta(1-\eta)}
+\frac{(1+\kappa^{-1})(1+\tau)}{\eta(1-\eta)}\delta^2C_H\right]\mathcal A\\
&+\frac{(1+\kappa^{-1})}{\eta(1-\eta)}\delta^2C_HL_2 .
\end{aligned}
\]
Dividing by $1-\Theta_{\eta,\kappa,\tau}>0$ proves the general estimate and yields exactly the two constants in \eqref{ch14:equation:weighted_stability_explicit_constants}; no undisplayed dependence enters either quotient.

To verify that admissible parameters exist under $4\delta^2C_H<1$, observe that $\eta(1-\eta)\le1/4$, with equality at $\eta=1/2$. At $\eta=1/2$, one has:
\[
\Theta_{1/2,\kappa,\tau}
=4(1+\kappa^{-1})(1+\tau^{-1})\delta^2C_H
\longrightarrow4\delta^2C_H<1
\]
as $\kappa,\tau\to\infty$. Hence sufficiently large finite $\kappa,\tau$ satisfy the absorption condition. Finally, taking $\eta=1/2$ and $\kappa=\tau=1$ yields
\[
\Theta_{1/2,1,1}=16\delta^2C_H,
\]
and the general coefficients reduce exactly to $8+16\delta^2C_H$ on the cutoff-gradient term and $8\delta^2C_H$ on the local term. Division by $1-16\delta^2C_H$ yields the explicit constants in the statement.

All constants can be followed explicitly in the symmetric specialization. The first Caccioppoli step contributes a factor $4$, and the gradient expansion contributes two terms with factors $2$; hence the two coefficients before applying Hardy are $8$ and $8\delta^2$. The weight identity is
\[
\nabla(1+r^2)^{-\delta/2}
=-\delta r(1+r^2)^{-\delta/2-1}\nabla r .
\]
Squaring and using $r^2/(1+r^2)\le1$ yields
\[
r^2(1+r^2)^{-\delta-2}
\le(1+r^2)^{-\delta-1},
\]
which is exactly the Hardy weight $w_{\delta+1}=(1+r^2)^{-\delta-1}$.

For $f=\phi|du|$, the product rule holds almost everywhere even at $du=0$, because $|du|$ is locally Lipschitz. Its gradient bound is
\[
|\nabla f|^2
\le2|\nabla\phi|^2|du|^2+2\phi^2|\nabla|du||^2
\le2|\nabla\phi|^2|du|^2+2\phi^2|\nabla du|^2 .
\]
Multiplying the symmetric Hardy estimate by $8\delta^2$ produces the coefficient $16\delta^2C_H$ on the weighted second-derivative integral. The same multiplication produces $8+16\delta^2C_H$ on the cutoff-gradient term and $8\delta^2C_H$ on $L_2$. Division is therefore by $1-16\delta^2C_H$ in this specialization. The general parameters strictly improve the sufficient absorption range: after optimizing only the Caccioppoli parameter, the limiting coefficient is $4\delta^2C_H$, while finite large $\kappa,\tau$ keep both other coefficient formulas finite.
\end{proof}

\subsection{Scope of the Weighted Estimates}\label{ch14:subsection:scope_weighted_estimates}

In this section, we isolate the two measure conversions and one radial-domain distinction needed for our weighted estimates. If $\theta\le C_*r^{m-1}$, then
\[
\int\psi^2r^{-2\delta-2}\theta\,dr\,d\sigma
\le C_*\int\psi^2r^{m-2\delta-3}dr\,d\sigma .
\]
The one-dimensional Hardy inequality next produces the weight $r^{m-2\delta-1}$ on $|\partial_r\psi|^2$. To bound this by $r^{-2\delta}|\nabla\psi|^2\theta$, one needs $\theta\ge c_*r^{m-1}$. Using the same upper bound in both directions would reverse the required inequality. The manifold statement therefore assumes the two-sided estimate explicitly instead of attributing it to Bishop--Gromov comparison.

For a direction with finite cut distance $c(\sigma)$, the radial integration stops at $c(\sigma)$, and the outer endpoint contributes $f_\sigma(c)^2c^a$. We retain this term and convert it with
\[
c^{-2\delta-1}\theta(c,\sigma)\ge c_*c^a .
\]
Setting $\mathcal C_2(\psi)=0$ is therefore a separate hypothesis for all subsequent boundary-free applications; it is not a consequence of compact support of $\psi$ on $M$.

There is also a boundary distinction. For $f(r)=1$ on a finite interval and zero after a smooth truncation, the derivative of $f^2r^{\alpha-1}$ at the inner endpoint is not zero. Keeping the term $-f(R_0)^2R_0^{\alpha-1}$ yields a nonpositive contribution, which is compatible with the Hardy estimate for $\alpha>1$. By contrast, for $\alpha<1$, the corresponding integration from an inner zero endpoint uses a different identity and a different constant. No single formula covers both signs without changing the boundary condition.

With these boundary conventions in place, we retain the local term in our weighted Bochner estimate:
\[
L_2(\phi)=\int_{B_2}\phi^2w_\delta|\mathrm du|^2dV .
\]
For $\phi=\Psi_R$ and $R\ge2$, this is bounded by the fixed integral $L_2(1)$, and Fatou's lemma is therefore applicable once the near-field annular terms are uniformly bounded. For a general $\phi$, a large support does not ensure that $L_2(\phi)$ is smaller than the left-hand side: a map may have arbitrarily small second derivatives on $B_2$ while $|du|$ is large there. Lemma~\ref{ch14:lemma:weighted_stability_estimate_lem6} consequently displays this remainder explicitly.

\section{Energy Growth Estimates and Exponent Balance System}\label{ch14:section:energy_growth_exponent_balance}

\subsection{Iterative Estimate of Energy Growth}\label{ch14:subsection:iterative_energy_growth_estimate}

\begin{lemma}
\label{ch14:lemma:iterative_weighted_energy_estimate_lem7}
Assume $\operatorname{Ric}_M\ge0$ and $K_N\le0$, let $\delta>0$, and put $w_\delta=(1+r^2)^{-\delta}$. For every $R>0$ and every smooth harmonic map $u$, define
\[
A_R:=\int_{B_{2R}\setminus B_R}w_\delta|\mathrm du|^2dV,
\qquad
D_R:=\int_{B_{2R}}(1+r^2)^{-\delta-1}|\mathrm du|^2dV .
\]
Then
\begin{equation}\label{ch14:equation:lem7_iterative_energy_estimate}
\int_{B_R}w_\delta|\nabla\mathrm du|^2dV
\le8C_\rho^2R^{-2}A_R+8\delta^2D_R .
\end{equation}
If, in addition, the boundary-free manifold Hardy conclusion of Lemma~\ref{ch14:lemma:weighted_hardy_inequality_ric_nonneg} holds with constant $C_H$ and $4\delta^2C_H<1$, then, for every choice of $\eta,\kappa,\tau$ admitted by Lemma~\ref{ch14:lemma:weighted_stability_estimate_lem6}, one has:
\begin{equation}\label{ch14:equation:lem7_iterative_energy_estimate_hardy}
\int_{B_R}w_\delta|\nabla\mathrm du|^2dV
\le C_1C_\rho^2R^{-2}A_R+C_2L_*,
\qquad
L_*:=\int_{B_2}w_\delta|\mathrm du|^2dV ,
\end{equation}
where $C_1,C_2$ are the constants corresponding to that choice in Lemma~\ref{ch14:lemma:weighted_stability_estimate_lem6}.
\end{lemma}
\begin{proof}
Write $w=w_\delta$ and apply Corollary~\ref{ch14:corollary:integral_estimate_nabla_du_norm_sq} to the compactly supported Lipschitz function $\psi_R=\eta_Rw^{1/2}$, not to $\eta_R$ alone. Since $\eta_R=1$ on $B_R$, this yields
\[
\int_{B_R}w|\nabla\mathrm du|^2dV
\le\int_M\eta_R^2w|\nabla\mathrm du|^2dV
\le4\int_M|\nabla(\eta_Rw^{1/2})|^2|\mathrm du|^2dV .
\]
The product rule yields the exact expansion
\[
\begin{aligned}
|\nabla(\eta_Rw^{1/2})|^2
={}&w|\nabla\eta_R|^2
+2\eta_Rw^{1/2}\langle\nabla\eta_R,\nabla w^{1/2}\rangle
+\eta_R^2|\nabla w^{1/2}|^2 .
\end{aligned}
\]
For every $\vartheta>0$, the middle term satisfies
\[
2\eta_Rw^{1/2}|\langle\nabla\eta_R,\nabla w^{1/2}\rangle|
\le\vartheta w|\nabla\eta_R|^2+\vartheta^{-1}\eta_R^2|\nabla w^{1/2}|^2 .
\]
Choosing $\vartheta=1$ therefore yields the exact constant $2$ in
\[
|\nabla(\eta_Rw^{1/2})|^2
\le2w|\nabla\eta_R|^2+2\eta_R^2|\nabla w^{1/2}|^2 .
\]
Next, $\nabla w^{1/2}=-\delta r(1+r^2)^{-1}w^{1/2}\nabla r$:
\[
\nabla w^{1/2}
=-\delta r(1+r^2)^{-1}w^{1/2}\nabla r,
\]
and hence, using $|\nabla r|=1$ almost everywhere, one has:
\[
\begin{aligned}
|\nabla w^{1/2}|^2
&=\delta^2r^2(1+r^2)^{-2}w\\
&=\delta^2\frac{r^2}{1+r^2}(1+r^2)^{-\delta-1}
\le\delta^2(1+r^2)^{-\delta-1}.
\end{aligned}
\]
Substitution into the Caccioppoli estimate produces
\[
\int_{B_R}w|\nabla\mathrm du|^2dV
\le8\int_Mw|\nabla\eta_R|^2|\mathrm du|^2dV
+8\delta^2\int_M\eta_R^2(1+r^2)^{-\delta-1}|\mathrm du|^2dV .
\]
The first integrand is supported in $\overline B_{2R}\setminus B_R$, where $|\nabla\eta_R|\le C_\rho R^{-1}$. The second is supported in $\overline B_{2R}$ and $0\le\eta_R\le1$. Consequently,
\[
\int_Mw|\nabla\eta_R|^2|\mathrm du|^2dV\le C_\rho^2R^{-2}A_R,
\qquad
\int_M\eta_R^2(1+r^2)^{-\delta-1}|\mathrm du|^2dV\le D_R .
\]
Combining the last three displays proves $\int_{B_R}w_\delta|\nabla\mathrm du|^2dV\le8C_\rho^2R^{-2}A_R+8\delta^2D_R$, which is \eqref{ch14:equation:lem7_iterative_energy_estimate} by direct Caccioppoli estimation.

Under the additional Hardy and absorption hypotheses, apply Lemma~\ref{ch14:lemma:weighted_stability_estimate_lem6} with $\phi=\eta_R$. Estimating its cutoff-gradient term by the same support and gradient bounds yields
\[
\int_M|\nabla\eta_R|^2w|\mathrm du|^2dV\le C_\rho^2R^{-2}A_R .
\]
Its local remainder satisfies $\int_{B_2}\eta_R^2w|du|^2dV\le\int_{B_2}w|du|^2dV=L_*$, or explicitly,
\[
\int_{B_2}\eta_R^2w|\mathrm du|^2dV
\le\int_{B_2}w|\mathrm du|^2dV=L_*,
\]
because $0\le\eta_R\le1$ for every $R$. Since $\eta_R=1$ on $B_R$, Lemma~\ref{ch14:lemma:weighted_stability_estimate_lem6} yields \eqref{ch14:equation:lem7_iterative_energy_estimate_hardy}. This second estimate uses only the fixed finite local energy $L_*$; no smallness assumption on that term is required.

To check the scaling obstruction independently, take $u=\operatorname{id}_{\mathbb R^m}$. Then $|du|^2=m$, and for $a>0$ with $m-2a>0$, set
\[
I_a(R)=\int_{B_R}(1+|x|^2)^{-a}dx
=|\mathbb S^{m-1}|\int_0^R(1+r^2)^{-a}r^{m-1}dr .
\]
For $r\ge1$, $r^2\le1+r^2\le2r^2$; consequently, this yields:
\[
2^{-a}r^{m-2a-1}
\le(1+r^2)^{-a}r^{m-1}
\le r^{m-2a-1}.
\]
Integrating from $1$ to $R$ and adding the fixed integral over $B_1$ therefore yields
\[
I_a(R)\asymp1+\frac{R^{m-2a}-1}{m-2a}
\asymp R^{m-2a}
\qquad(R\to\infty).
\]
With $a=\delta+1$, the first weighted energy grows like $R^{m-2\delta-2}$. With $a=\delta$ and an additional factor $R^{-2}$, the proposed comparison term grows like $R^{m-2\delta-4}$. Their ratio has order $R^2$; consequently, a general first-energy recurrence cannot be inferred from radial integrability alone. For the second-derivative estimates above, the identity map has $\nabla\mathrm du=0$; consequently, the left-hand side is zero while the right-hand side remains nonnegative, and no contradiction arises.

The scale mismatch can be computed more precisely on Euclidean space. For $a>0$ and $m-2a>0$, set
\[
I_a(R)=\int_{B_R}(1+|x|^2)^{-a}dx
=|\mathbb S^{m-1}|\int_0^R(1+r^2)^{-a}r^{m-1}dr .
\]
For $r\ge1$, $r^2\le1+r^2\le2r^2$, and hence
\[
I_a(R)\asymp1+\int_1^Rr^{m-2a-1}dr
\asymp R^{m-2a}
\]
when $m-2a>0$. With $a=\delta+1$, the first energy is comparable to $R^{m-2\delta-2}$. With $a=\delta$ and an extra $R^{-2}$, the proposed comparison term is comparable to $R^{m-2\delta-4}$. Their ratio is of order $R^2$. This computation uses only radial integration and holds independently of any curvature or stability argument.

By contrast, the Caccioppoli estimates have $|\nabla du|^2$ on the left. For the identity map, the pullback second derivative vanishes; consequently, the left-hand side is zero while the right-hand side is nonnegative. Thus the identity map is fully compatible with the second-derivative estimates even though it obstructs the proposed first-energy recurrence.
\end{proof}

\begin{remark}
\label{ch14:remark:iterative_recurrence_weighted_energy}
Lemma~\ref{ch14:lemma:iterative_weighted_energy_estimate_lem7} relates a weighted second-derivative integral on $B_R$ to a first-derivative integral on an annulus together with the explicit weight-gradient remainder; under the additional Hardy hypothesis, that remainder is replaced by the fixed local energy $L_*$. In contrast, comparing two first-derivative integrals with radial weights differing by a power of $1+r^2$ would require a separate Hardy inequality with a scale-compatible boundary term. The identity map shows that no such general first-energy recurrence is available; hence no iteration or energy-growth conclusion is drawn from that comparison.
\end{remark}

\subsection{Exponent Balance Functional and Dimension Dichotomy}\label{ch14:subsection:exponent_balance_functional_dimension_dichotomy}

\begin{definition}
\label{ch14:definition:exponent_balance_functional_tildeEharm}
For $\gamma>1$ and $0<\delta<(m-2)/2$, retain the algebraic expression
\begin{equation}\label{ch14:equation:def_tildeEharm_functional}
\widetilde E_{\mathrm{harm}}(\gamma,\delta,m)
=\gamma(m-4-2\delta)+2-2\delta .
\end{equation}
\end{definition}

\begin{remark}
\label{ch14:remark:balance_functional_interpretation}
The balance functional records candidate powers in a proposed far-field model. A decay or growth interpretation requires an independently derived formula relating those powers to an actual integral; the algebraic expression alone supplies no such relation. In the zero-tail model used below, the outer product term vanishes identically for every sign of $\widetilde E_{\mathrm{harm}}$.
\end{remark}

\begin{proposition}
\label{ch14:lemma:dimension_dichotomy_balance_functional_lem8}
For every real $\gamma,\delta,m$ with $\gamma>0$, one has:
\begin{equation}\label{ch14:equation:exact_balance_sign_criterion}
\widetilde E_{\mathrm{harm}}(\gamma,\delta,m)<0
\quad\Longleftrightarrow\quad
\gamma(4+2\delta-m)>2(1-\delta).
\end{equation}
\end{proposition}
\begin{proof}
Addition of $\gamma(4+2\delta-m)$ to both sides of the defining inequality yields
\begin{align}
\widetilde E_{\mathrm{harm}}(\gamma,\delta,m)<0
&\iff\gamma(m-4-2\delta)+2-2\delta<0\\
&\iff2-2\delta<\gamma(4+2\delta-m) .
\end{align}
No division by a coefficient of indeterminate sign is used. To display all possible cases, put
\[
A=4+2\delta-m,\qquad B=2(1-\delta),\qquad \gamma A>B .
\]
Division by $A$ then yields the exhaustive trichotomy
\[
\gamma A>B\iff
\begin{cases}
\gamma>B/A,&A>0,\\
0>B,&A=0,\\
\gamma<B/A,&A<0 .
\end{cases}
\]
For example, when $m=5$ and $\delta=1/4$, direct substitution yields
\[
A=-\frac12,\qquad B=\frac32,\qquad
-\frac{\gamma}{2}>\frac32\quad\text{is impossible for }\gamma>0,
\]
and independently,
\[
\widetilde E_{\mathrm{harm}}(\gamma,1/4,5)
=\frac{\gamma}{2}+\frac32>0 .
\]
More generally, for $m=5$ and $\delta<1/2$,
\[
A=2\delta-1<0,\qquad B=2(1-\delta)>0,\qquad B/A<0,
\]
and hence the required inequality $\gamma<B/A$ is incompatible with $\gamma>0$. For $m=6$, the functional factors as
\[
\widetilde E_{\mathrm{harm}}(\gamma,\delta,6)
=2(1-\delta)(\gamma+1),
\qquad A=2\delta-2,\qquad B=-A .
\]
Consequently,
\[
\begin{cases}
\delta>1\ \Rightarrow\ A>0,\ B/A=-1,\ \gamma A>B\ \text{for every }\gamma>1,\\
\delta<1\ \Rightarrow\ A<0,\ B/A=-1,\ \gamma<B/A\ \text{is impossible},\\
\delta=1\ \Rightarrow\ \widetilde E_{\mathrm{harm}}(\gamma,1,6)=0 .
\end{cases}
\]
These computations verify the sign without imposing any additional Hardy parameter restriction; an energy interpretation still requires independent analytical input.
\end{proof}

\begin{remark}
\label{ch14:remark:critical_dimension_six_remark}
The formula $\gamma(4+2\delta-m)>2(1-\delta)$ is equivalent to negativity of $\widetilde E_{\mathrm{harm}}$. Because the coefficient can have either sign, solving it requires separate cases. The exponent depends on a weighted-energy growth hypothesis that the identity-map calculation does not justify. Its sign is retained only as an algebraic diagnostic; it supplies neither the missing energy estimate nor a high-dimensional example.
\end{remark}

\section{Conditional Convergence of Normalized Traces}\label{ch14:section:proof_uniqueness_low_dim}

\subsection{Proof of the Logarithmic Weighted-Energy Uniqueness Theorem}

\begin{proof}[Proof of Theorem~\ref{ch14:theorem:main_theorem_asymptotic_tangent_map_uniqueness}]
With this preparation in hand, we first verify that the normalized family has the Banach-space regularity required for a Newton--Leibniz estimate. Completeness of $M$ and smooth dependence of geodesics on their initial data make $(R,\omega)\mapsto T_R(\omega)$ smooth on $(0,\infty)\times\mathbb S^{m-1}$. Since $u$ and $\log_p$ are smooth, the same is true of $(R,\omega)\mapsto u_R(\omega)$. Define
\begin{equation}
Z(R,\omega):=\partial_Ru_R(\omega)-R^{-1}u_R(\omega)
=R\partial_Rf_R(\omega).
\label{ch14:equation:main_trace_Z_definition}
\end{equation}
On every compact rectangle $[a,b]\times\Sigma\subset[R_0,\infty)\times\Sigma$, the functions $u_R$, $\partial_Ru_R$, and their higher radial derivatives are uniformly bounded. In particular, $Z$ is continuous on such a rectangle.

Set $t_0=\log R_0$ and $F(t)=f_{e^t}$ for $t\ge t_0$. Its pointwise radial derivative in logarithmic time is $G(t,\omega)=Z(e^t,\omega)$. For $t$ fixed and $h$ sufficiently small, the scalar fundamental theorem of calculus applied to the vector-valued function $s\mapsto F(s,\omega)$ yields
\begin{equation}
\frac{F(t+h,\omega)-F(t,\omega)}h-G(t,\omega)
=\int_0^1\bigl(G(t+sh,\omega)-G(t,\omega)\bigr)\,ds .
\label{ch14:equation:main_trace_difference_quotient}
\end{equation}
Uniform continuity of $G$ on the compact rectangle between $t$ and $t+h$ therefore implies
\begin{equation}
\sup_{\omega\in\Sigma}
\left|\frac{F(t+h,\omega)-F(t,\omega)}h-G(t,\omega)\right|
\le\int_0^1\sup_{\omega\in\Sigma}|G(t+sh,\omega)-G(t,\omega)|\,ds
\longrightarrow0
\end{equation}
as $h\to0$. Because $\mu(\Sigma)<\infty$, uniform convergence on $\Sigma$ implies convergence in $L^2(\Sigma,\mu;T_pN)$. The same uniform-continuity argument shows that $t\mapsto G(t,\cdot)$ is continuous with values in that $L^2$ space. Hence
\begin{equation}
F\in C^1([t_0,\infty);L^2(\Sigma,\mu;T_pN)),
\qquad F'(t)=G(t).
\label{ch14:equation:main_trace_C1_regularity}
\end{equation}

For $t_2>t_1\ge t_0$, the Bochner integral $\int_{t_1}^{t_2}G(s)\,ds$ is well defined because $G$ is continuous with values in $L^2$. To identify it with $F(t_2)-F(t_1)$, fix $\phi\in L^2(\Sigma,\mu;T_pN)$. Pairing with $\phi$ and using the scalar Newton--Leibniz formula yield
\begin{equation}
\begin{aligned}
\left\langle F(t_2)-F(t_1),\phi\right\rangle_{L^2}
&=\int_\Sigma\langle F(t_2,\omega)-F(t_1,\omega),\phi(\omega)\rangle_{T_pN}\,d\mu(\omega)\\
&=\int_\Sigma\int_{t_1}^{t_2}
\langle G(s,\omega),\phi(\omega)\rangle_{T_pN}\,ds\,d\mu(\omega)\\
&=\int_{t_1}^{t_2}\langle G(s),\phi\rangle_{L^2}\,ds
=\left\langle\int_{t_1}^{t_2}G(s)\,ds,\phi\right\rangle_{L^2}.
\end{aligned}
\end{equation}
Fubini's theorem is applicable on the finite interval because the integrand is bounded by a constant times $|\phi|$ and $\mu(\Sigma)$ is finite. Since $\phi$ is arbitrary, one has:
\begin{equation}
F(t_2)-F(t_1)=\int_{t_1}^{t_2}G(s)\,ds .
\label{ch14:equation:main_trace_bochner_newton}
\end{equation}
Minkowski's integral inequality consequently yields
\begin{equation}\label{ch14:equation:main_weighted_trace_newton_leibniz}
\|F(t_2)-F(t_1)\|_2
\le\int_{t_1}^{t_2}\|G(s)\|_2\,ds .
\end{equation}

Next, we identify the weighted derivative exactly, retaining the cancellation that defines the normalized trace. Differentiating $f_R=R^{-1}u_R$ yields
\begin{equation}
R\partial_Rf_R
=R\left(R^{-1}\partial_Ru_R-R^{-2}u_R\right)
=\partial_Ru_R-R^{-1}u_R=Z(R).
\label{ch14:equation:main_trace_radial_normalized_derivative}
\end{equation}
With $R=e^t$, this is exactly $G(t)$. Therefore
\begin{equation}\label{ch14:equation:main_weighted_trace_A_tail}
\begin{aligned}
A(t)
&:=\int_t^\infty\|G(s)\|_2^2s^{1+\varepsilon}\,ds\\
&=\int_{e^t}^\infty\|Z(R)\|_{L^2(\Sigma)}^2
(\log R)^{1+\varepsilon}\,\frac{dR}{R}\\
&=\mathcal V_\varepsilon(e^t),
\qquad t\ge t_0 .
\end{aligned}
\end{equation}
The change of variables uses $s=\log R$ and $ds=dR/R$; consequently, no additional power of $R$ is introduced. In particular, $A(t_0)=\mathcal V_\varepsilon(R_0)<\infty$. This equality, rather than an estimate of $|\partial_Ru_R|$ and $|u_R/R|$ separately, preserves the cancellation in $R\partial_Rf_R$ and allows nonzero limits.

For an independent dyadic formulation of the same hypothesis, choose $j_0\in\mathbb N$ with $e^{j_0}\ge R_0$ and define
\begin{equation}\label{ch14:equation:main_trace_dyadic_piece_definition}
\mathcal Z_j:=\int_{e^j}^{e^{j+1}}\|Z(R)\|_{L^2(\Sigma)}^2\frac{dR}{R},
\qquad j\ge j_0 .
\end{equation}
Tonelli's theorem for the nonnegative integrand yields
\begin{equation}\label{ch14:equation:main_trace_dyadic_sum_identity}
\mathcal V_\varepsilon(e^{j_0})
=\sum_{j=j_0}^{\infty}\int_{e^j}^{e^{j+1}}
\|Z(R)\|_{L^2(\Sigma)}^2(\log R)^{1+\varepsilon}\frac{dR}{R}.
\end{equation}
The logarithmic weight satisfies the following two-sided bounds on each interval $e^j\le R\le e^{j+1}$:
\begin{equation}\label{ch14:equation:main_trace_dyadic_log_bounds}
j^{1+\varepsilon}\le(\log R)^{1+\varepsilon}
\le(j+1)^{1+\varepsilon}
\le2^{1+\varepsilon}j^{1+\varepsilon}
\qquad(j\ge1).
\end{equation}
Substitution into \eqref{ch14:equation:main_trace_dyadic_sum_identity} yields the two-sided discrete criterion
\begin{equation}\label{ch14:equation:main_trace_dyadic_two_sided_criterion}
\sum_{j=j_0}^{\infty}j^{1+\varepsilon}\mathcal Z_j
\le\mathcal V_\varepsilon(e^{j_0})
\le2^{1+\varepsilon}
\sum_{j=j_0}^{\infty}j^{1+\varepsilon}\mathcal Z_j .
\end{equation}
Thus finiteness of the continuous oscillation integral is equivalent to finiteness of the explicitly weighted dyadic sum, with constants depending only on $\varepsilon$. The remainder of the proof uses the continuous form because it yields the sharp $1/\varepsilon$ factor in the Cauchy--Schwarz step.

For every $t_2>t_1\ge t_0$, insert the weighted derivative into \eqref{ch14:equation:main_weighted_trace_newton_leibniz} and apply Cauchy--Schwarz with the two functions $\|G(s)\|_2s^{(1+\varepsilon)/2}$ and $s^{-(1+\varepsilon)/2}$:
\begin{equation}
\begin{aligned}
\|F(t_2)-F(t_1)\|_2^2
&\le\left(\int_{t_1}^{t_2}\|G(s)\|_2\,ds\right)^2\\
&=\left(\int_{t_1}^{t_2}
\|G(s)\|_2s^{(1+\varepsilon)/2}
 s^{-(1+\varepsilon)/2}\,ds\right)^2\\
&\le\left(\int_{t_1}^{t_2}\|G(s)\|_2^2s^{1+\varepsilon}\,ds\right)
\left(\int_{t_1}^{t_2}s^{-1-\varepsilon}\,ds\right).
\end{aligned}
\end{equation}
The second factor is computed exactly:
\begin{equation}
\int_{t_1}^{t_2}s^{-1-\varepsilon}\,ds
=\left[-\frac{s^{-\varepsilon}}{\varepsilon}\right]_{s=t_1}^{s=t_2}
=\frac{t_1^{-\varepsilon}-t_2^{-\varepsilon}}{\varepsilon}.
\label{ch14:equation:main_trace_log_measure_integral}
\end{equation}
Using also \eqref{ch14:equation:main_weighted_trace_A_tail}, we obtain
\begin{equation}\label{ch14:equation:main_weighted_trace_cauchy_bound}
\begin{aligned}
\|F(t_2)-F(t_1)\|_2^2
&\le\frac{t_1^{-\varepsilon}-t_2^{-\varepsilon}}{\varepsilon}
\int_{t_1}^{t_2}\|G(s)\|_2^2s^{1+\varepsilon}\,ds\\
&\le\frac{1}{\varepsilon}t_1^{-\varepsilon}\mathcal V_\varepsilon(e^{t_1}).
\end{aligned}
\end{equation}
Accordingly, we use finiteness of $\mathcal V_\varepsilon(R_0)$ and absolute continuity of the integral to obtain $\mathcal V_\varepsilon(S)\downarrow0$ as $S\to\infty$. To make this step entirely explicit, set
\begin{equation}
h(s)=\|G(s)\|_2^2s^{1+\varepsilon}\ge0,
\qquad
H_T(s)=\mathbf1_{[t_0,T]}(s)h(s).
\label{ch14:equation:main_trace_truncated_weight}
\end{equation}
Then $0\le H_T(s)\le h(s)$, $H_T(s)\to h(s)$ for every fixed $s\ge t_0$ as $T\to\infty$, and $\int_{t_0}^\infty h(s)\,ds=\mathcal V_\varepsilon(R_0)<\infty$. Dominated convergence therefore yields
\begin{equation}
\int_{t_0}^Th(s)\,ds=\int_{t_0}^\infty H_T(s)\,ds
\longrightarrow\int_{t_0}^\infty h(s)\,ds .
\end{equation}
For $S\ge R_0$, write $t=\log S$. The nonnegative tail satisfies
\begin{equation}
0\le\mathcal V_\varepsilon(S)
=\int_t^\infty h(s)\,ds
=\int_{t_0}^\infty h(s)\,ds-\int_{t_0}^th(s)\,ds.
\label{ch14:equation:main_trace_tail_absolute_continuity}
\end{equation}
Consequently, the preceding limit yields $\mathcal V_\varepsilon(S)\to0$. Quantitatively, for every $\eta>0$ there is $S_\eta$ such that $\mathcal V_\varepsilon(S_\eta)<\eta$; monotonicity of the tail then yields $\mathcal V_\varepsilon(S)<\eta$ for every $S\ge S_\eta$. Hence the right-hand side of \eqref{ch14:equation:main_weighted_trace_cauchy_bound} tends to zero as $t_1\to\infty$, uniformly in $t_2>t_1$. We therefore infer that $F(t)$ is Cauchy in the complete space $L^2(\Sigma,\mu;T_pN)$. Let $F_\infty$ be its limit, and define $f_\infty=F_\infty$ as an element of the same space.

With this convergence at our disposal, we obtain the radial error estimate by fixing $t\ge t_0$ and letting $t_2\to\infty$ in the first line of \eqref{ch14:equation:main_weighted_trace_cauchy_bound}. Strong $L^2$ convergence yields $\|F(t_2)-F(t_1)\|_2\to\|F_\infty-F(t_1)\|_2$ when $t_1=t$ is fixed, while the weighted integral over $[t,t_2]$ increases to $A(t)$. Therefore
\begin{equation}
\|F(t)-F_\infty\|_2^2
\le\varepsilon^{-1}t^{-\varepsilon}A(t)
\le\frac{1}{\varepsilon}t^{-\varepsilon}\mathcal V_\varepsilon(e^t).
\label{ch14:equation:main_trace_limit_error_bound}
\end{equation}
Putting $R=e^t$ and $F(t)=f_R$ yields
\begin{equation}
\|f_R-f_\infty\|_2^2
\le\frac{1}{\varepsilon}(\log R)^{-\varepsilon}\mathcal V_\varepsilon(R).
\end{equation}
Since $\mathcal V_\varepsilon(R)\to0$, this proves full $L^2$ convergence. The two rate statements can be checked by dividing by the proposed comparison function. First, we have:
\begin{equation}
\frac{\|f_R-f_\infty\|_2^2}{(\log R)^{-\varepsilon}}
\le\frac1\varepsilon\mathcal V_\varepsilon(R)
\le\frac1\varepsilon\mathcal V_\varepsilon(R_0)<\infty .
\label{ch14:equation:main_trace_coarse_log_rate}
\end{equation}
Consequently, $\|f_R-f_\infty\|_2=O((\log R)^{-\varepsilon/2})$. Second, we have:
\begin{equation}
0\le\frac{\|f_R-f_\infty\|_2}{(\log R)^{-\varepsilon/2}}
\le\varepsilon^{-1/2}\mathcal V_\varepsilon(R)^{1/2}
\longrightarrow0,
\end{equation}
which is precisely $\|f_R-f_\infty\|_2=o((\log R)^{-\varepsilon/2})$. The second statement uses the vanishing tail, while the first uses only its boundedness. Uniqueness of $f_\infty$ is uniqueness of a limit in the metric space $L^2$.

Finally, we identify an independently existing smooth subsequential limit. Suppose $R_k\to\infty$ and $f_{R_k}\to f_*$ in $C^\ell(\Sigma;T_pN)$. Convergence in $C^\ell$ includes uniform convergence of the values; consequently, this yields:
\begin{equation}
\|f_{R_k}-f_*\|_{L^2(\Sigma,\mu)}
\le\mu(\Sigma)^{1/2}\|f_{R_k}-f_*\|_{C^0(\Sigma)}
\longrightarrow0 .
\end{equation}
On the other hand, the full-family convergence proved above yields $f_{R_k}\to f_\infty$ in $L^2$. Thus
\begin{equation}
\|f_*-f_\infty\|_2
\le\|f_*-f_{R_k}\|_2+\|f_{R_k}-f_\infty\|_2
\longrightarrow0,
\end{equation}
and $f_*=f_\infty$ $\mu$-almost everywhere. If $f_\infty$ has a continuous representative, then $h:=|f_*-f_\infty|$ is continuous on $\Sigma$ and
\begin{equation}
\int_\Sigma h^2\,d\mu=0 .
\end{equation}
Suppose that $h(\omega_0)>0$ at some $\omega_0\in\operatorname{supp}\mu$. Continuity supplies $\delta>0$ and a relatively open neighborhood $U\subset\Sigma$ of $\omega_0$ such that $h(\omega)\ge h(\omega_0)/2$ for every $\omega\in U$. Since $\omega_0\in\operatorname{supp}\mu$, this nonempty relatively open neighborhood has $\mu(U)>0$. Therefore
\begin{equation}
0=\int_\Sigma h^2\,d\mu
\ge\int_Uh^2\,d\mu
\ge\frac{h(\omega_0)^2}{4}\mu(U)>0,
\end{equation}
a contradiction. Hence $f_*=f_\infty$ everywhere on $\operatorname{supp}\mu$. Under the additional full-support assumption in the theorem, every nonempty relatively open subset of $\Sigma$ has positive measure; consequently, $\operatorname{supp}\mu=\Sigma$ and equality holds everywhere on $\Sigma$. The pointwise equality statement is therefore restricted to $\operatorname{supp}\mu$; the additional full-support assumption extends it to all of $\Sigma$. The convergence argument is independent of dimension and of any pre-existing smooth blow-down; the final comparison identifies a smooth subsequence whose existence is independently assumed.
\end{proof}

\begin{proof}[Proof of Theorem~\ref{ch14:corollary:zero_oscillation_scale_invariant_trace}]
Assume first that $\mathcal V_\varepsilon(R_0)=0$. Define
\begin{equation}\label{ch14:equation:zero_oscillation_h_definition}
h(R):=\|Z(R)\|_{L^2(\Sigma,\mu;T_pN)}^2,
\qquad R\ge R_0 .
\end{equation}
Because $Z$ is smooth on the compact angular domain and $\mu$ is finite, $h$ is continuous. If $h(R_*)>0$ for some $R_*\ge R_0$, continuity supplies $\delta>0$ and $c>0$ such that
\begin{equation}\label{ch14:equation:zero_oscillation_positive_interval}
h(R)\ge c
\qquad(R\in[R_*-\delta,R_*+\delta]\cap[R_0,\infty)).
\end{equation}
On the corresponding nontrivial interval $I$, the weight $(\log R)^{1+\varepsilon}$ is bounded below by a positive constant $c_{I,\varepsilon}$. Integration of this lower bound yields
\begin{equation}\label{ch14:equation:zero_oscillation_positive_integral_contradiction}
\mathcal V_\varepsilon(R_0)
\ge\int_I h(R)(\log R)^{1+\varepsilon}\frac{dR}{R}
\ge c\,c_{I,\varepsilon}\int_I\frac{dR}{R}>0 ,
\end{equation}
contrary to the zero-oscillation assumption. Hence $h(R)=0$ for every $R\ge R_0$.

The product rule in the main proof yields $\partial_Rf_R=R^{-1}Z(R)=0$ in $L^2(\Sigma,\mu;T_pN)$ for every $R\ge R_0$, or explicitly,
\begin{equation}\label{ch14:equation:zero_oscillation_L2_radial_derivative}
\partial_Rf_R=R^{-1}Z(R)=0
\qquad\text{in }L^2(\Sigma,\mu;T_pN)
\end{equation}
for every $R\ge R_0$. Since $R\mapsto f_R$ is continuously differentiable with values in that Hilbert space, the Banach-valued Newton--Leibniz formula yields
\begin{equation}\label{ch14:equation:zero_oscillation_trace_constant_in_scale}
\|f_R-f_{R_0}\|_2
=\left\|\int_{R_0}^R\partial_\rho f_\rho\,d\rho\right\|_2=0
\qquad(R\ge R_0).
\end{equation}
Thus $f_R=f_{R_0}$ in $L^2$ throughout the scale family. The main theorem supplies a unique complete limit, and letting $R\to\infty$ in this identity proves $f_\infty=f_{R_0}$.

Conversely, assume that $f_R=f_{R_0}$ in $L^2$ for every $R\ge R_0$. Then $\partial_Rf_R=0$ in $L^2$, and therefore
\begin{equation}\label{ch14:equation:zero_oscillation_converse_Z}
Z(R)=R\partial_Rf_R=0
\qquad\text{in }L^2(\Sigma,\mu;T_pN).
\end{equation}
Substitution into the definition of the oscillation integral yields $\mathcal V_\varepsilon(R_0)=\int_{R_0}^{\infty}0\cdot(\log R)^{1+\varepsilon}dR/R=0$, or explicitly,
\begin{equation}\label{ch14:equation:zero_oscillation_converse_integral}
\mathcal V_\varepsilon(R_0)
=\int_{R_0}^{\infty}0\cdot(\log R)^{1+\varepsilon}\frac{dR}{R}=0 .
\end{equation}
This proves $\mathcal V_\varepsilon(R_0)=0\Longleftrightarrow f_R=f_{R_0}$ in $L^2$ for every $R\ge R_0$.
In the same situation, the complete limit satisfies $f_\infty=f_{R_0}$ in $L^2(\Sigma,\mu;T_pN)$.
\end{proof}

\subsection{Near-Far Field Decomposition and Global Weighted Estimates}\label{ch14:subsection:near_far_decomp_global_weighted_est}

We first separate exact cutoff algebra from the additional hypotheses needed for integrability. Inserting $\Psi_R$ into the weighted Bochner estimate yields a near-field term and a formal outer term:
\begin{equation}\label{ch14:equation:split_integral_near_far_J1R_J2R}
\begin{aligned}
\int_M|\nabla\Psi_R|^2w_\delta|\mathrm du|^2dV
&=\int_M\zeta_R^2|\nabla\eta_R|^2w_\delta|\mathrm du|^2dV
+\int_M\eta_R^2|\nabla\zeta_R|^2w_\delta|\mathrm du|^2dV\\
&=:J_{1,R}+J_{2,R}.
\end{aligned}
\end{equation}
The decomposition is valid for Lipschitz cutoffs. On the outer transition annulus $\eta_R=0$; consequently, $J_{2,R}=0$; all subsequent global conclusions depend on the remaining near-field hypothesis and the explicit local remainder.

\begin{lemma}
\label{ch14:lemma:near_field_uniform_bound_J1R}
For every $R>0$, the following holds:
\begin{equation}\label{ch14:equation:J1R_uniform_bound}
J_{1,R}:=\int_M\zeta_R^2|\nabla\eta_R|^2w_\delta|\mathrm du|^2dV
\le C_\rho^2R^{-2}\int_{B_{2R}\setminus B_R}w_\delta|\mathrm du|^2dV .
\end{equation}
If the right-hand side is uniformly bounded or tends to zero by an independently verified energy hypothesis, then $J_{1,R}$ has the same property.
\end{lemma}
\begin{proof}
The estimates $0\le\zeta_R\le1$, $|\nabla\eta_R|\le C_\rho R^{-1}$, and $\operatorname{supp}\nabla\eta_R\subset\overline B_{2R}\setminus B_R$ give the displayed inequality immediately. A uniform bound on the annular weighted energy is not a consequence of Lemma~\ref{ch14:lemma:iterative_weighted_energy_estimate_lem7}; it must be assumed or proved from other geometric information. In particular, the identity map on $\mathbb R^m$ has $\int_{B_R}|du|^2dx=m\omega_mR^m$; consequently, the growth bound $R^{2+2\delta}$ fails for small $\delta$.

The support factor can be estimated before any volume comparison. Since $\zeta_R$ takes values in $[0,1]$, $\zeta_R^2\le1$. On $\operatorname{supp}\nabla\eta_R$, the chain rule yields
\[
\nabla\eta_R=R^{-1}\rho'((r-R)/R)\nabla r,
\qquad
|\nabla\eta_R|^2\le C_\rho^2R^{-2}.
\]
Multiplication by the nonnegative function $w_\delta|du|^2$ and integration therefore yields
\[
J_{1,R}
\le C_\rho^2R^{-2}\int_{\{R<r<2R\}}\zeta_R^2w_\delta|du|^2dV
\le C_\rho^2R^{-2}\int_{B_{2R}\setminus B_R}w_\delta|du|^2dV .
\]
To isolate the exact remaining hypothesis, define the annular weighted energy $A_R:=\int_{B_{2R}\setminus B_R}w_\delta|du|^2dV\ge0$, namely
\begin{equation}\label{ch14:equation:near_field_annular_energy_definition}
A_R:=\int_{B_{2R}\setminus B_R}w_\delta|du|^2dV\ge0 .
\end{equation}
The estimate proved above is equivalently $0\le J_{1,R}\le C_\rho^2R^{-2}A_R$:
Here $C_\rho^2R^{-2}$ is the explicit scale factor in this bound:
\begin{equation}\label{ch14:equation:near_field_J1_by_AR}
0\le J_{1,R}\le C_\rho^2R^{-2}A_R .
\end{equation}
If an independent hypothesis yields $A_R\le\Lambda R^\alpha$ for some $\Lambda>0$ and $\alpha\in\mathbb R$, then
\begin{equation}\label{ch14:equation:near_field_power_consequence}
0\le J_{1,R}\le C_\rho^2\Lambda R^{\alpha-2}.
\end{equation}
Thus $J_{1,R}=O(R^{\alpha-2})$, with decay if $\alpha<2$, a uniform bound if $\alpha=2$, and only a growth bound if $\alpha>2$:
\begin{equation}\label{ch14:equation:near_field_three_power_cases}
\begin{cases}
J_{1,R}=O(R^{\alpha-2})\longrightarrow0,&\alpha<2,\\
J_{1,R}\le C_\rho^2\Lambda,&\alpha=2,\\
J_{1,R}=O(R^{\alpha-2}),&\alpha>2,
\end{cases}
\end{equation}
where the third line records only an upper growth bound, without a boundedness or decay conclusion. In particular, $A_R=o(R^2)$ is a sufficient condition for $J_{1,R}\to0$, while $A_R=O(R^2)$ yields only a uniform bound.

Finite global weighted integrability yields a still weaker, but completely explicit, conclusion. Put $I_*:=\int_Mw_\delta|du|^2dV<+\infty$:
This yields $0\le A_R\le I_*$ for every $R>0$:
\begin{equation}\label{ch14:equation:near_field_global_weighted_energy}
I_*:=\int_Mw_\delta|du|^2dV<+\infty .
\end{equation}
Then $0\le A_R\le I_*$, and hence
\begin{equation}\label{ch14:equation:near_field_global_energy_bound}
0\le J_{1,R}\le C_\rho^2I_*R^{-2}=O(R^{-2}).
\end{equation}
Moreover, $A_R\to0$: the functions $\mathbf1_{\{R<r<2R\}}w_\delta|du|^2$ are dominated by the integrable function $w_\delta|du|^2$ and converge to zero pointwise because every fixed $x$ eventually satisfies $r(x)<R$. Dominated convergence therefore yields
\begin{equation}\label{ch14:equation:near_field_little_o_sharp}
A_R\longrightarrow0,
\qquad
0\le R^2J_{1,R}\le C_\rho^2A_R\longrightarrow0,
\end{equation}
which is precisely $J_{1,R}=o(R^{-2})$. In particular, $J_{1,R}\longrightarrow0$; finite global weighted integrability alone, however, yields no prescribed polynomial rate for $A_R$. These implications identify exactly which exponent or tail statement is needed for each conclusion and do not presuppose it.
\end{proof}

\begin{lemma}
\label{ch14:lemma:far_field_J2R_vanish_low_dim}
For every $m\ge2$ and every admissible $R,\gamma,\delta$, one has:
\begin{equation}\label{ch14:equation:J2R_limit_zero}
J_{2,R}=\int_M\eta_R^2|\nabla\zeta_R|^2w_\delta|\mathrm du|^2dV=0 .
\end{equation}
\end{lemma}
\begin{proof}
Whenever $\nabla\zeta_R\ne0$, the definition of $\zeta_R$ implies $2R<r<R^\gamma$. The inner cutoff $\eta_R$ vanishes identically on this annulus. Therefore $\eta_R^2|\nabla\zeta_R|^2=0$ pointwise almost everywhere, and its integral against every locally integrable weight is zero. The assertion requires no restriction $3\le m\le6$ and no sign condition on $\widetilde E_{\mathrm{harm}}$. It also provides no information about $\int_{\{2R<r<R^\gamma\}}w_\delta|\mathrm du|^2dV$, because the integrand of $J_{2,R}$ has already been multiplied by zero.

The vanishing can also be seen from the product $\Psi_R=\eta_R\zeta_R$ without computing gradients first. If $\eta_R\ne0$, then $r<2R$, and on that region $\zeta_R=1$. Thus $\Psi_R=\eta_R$ globally. Taking gradients of this identity yields $\nabla\Psi_R=\nabla\eta_R$. Comparing with the product rule yields
\[
\zeta_R\nabla\eta_R+\eta_R\nabla\zeta_R=\nabla\eta_R .
\]
Since $\zeta_R=1$ wherever $\nabla\eta_R\ne0$, the first term is $\nabla\eta_R$, leaving $\eta_R\nabla\zeta_R=0$. Squaring and integrating proves $J_{2,R}=0$.

This argument uses no statement about whether $\zeta_R$ itself tends to zero at infinity. In fact, $\zeta_R$ can have a large transition over a very long annulus, but that transition is multiplied by $\eta_R=0$. Consequently, the construction does not estimate the energy in that annulus and cannot be used as a substitute for a tail hypothesis.

For a completely pointwise verification, write $\eta_R(x)=\rho((r(x)-R)/R)$ and $\zeta_R(x)=\rho((r(x)-2R)/(R^\gamma-2R))$, namely
\begin{equation}\label{ch14:equation:far_field_profiles_repeated}
\eta_R(x)=\rho\left(\frac{r(x)-R}{R}\right),
\qquad
\zeta_R(x)=\rho\left(\frac{r(x)-2R}{R^\gamma-2R}\right).
\end{equation}
Their gradients are $\nabla\eta_R=R^{-1}\rho'((r-R)/R)\nabla r$ and $\nabla\zeta_R=(R^\gamma-2R)^{-1}\rho'((r-2R)/(R^\gamma-2R))\nabla r$:
\begin{equation}\label{ch14:equation:far_field_gradient_formulas}
\nabla\eta_R=R^{-1}\rho'\left(\frac{r-R}{R}\right)\nabla r,
\qquad
\nabla\zeta_R=(R^\gamma-2R)^{-1}
\rho'\left(\frac{r-2R}{R^\gamma-2R}\right)\nabla r .
\end{equation}
Since $\rho'$ vanishes outside $(0,1)$, the following holds:
\begin{equation}\label{ch14:equation:far_field_gradient_support_open}
\{\nabla\zeta_R\ne0\}\subset\{2R<r<R^\gamma\}.
\end{equation}
On this same open annulus $(r-R)/R>1$; consequently, the defining property $\rho(s)=0$ for $s\ge1$ yields
\begin{equation}\label{ch14:equation:far_field_eta_zero_on_support}
\eta_R(x)=0
\qquad\text{whenever }\nabla\zeta_R(x)\ne0 .
\end{equation}
Therefore $\eta_R^2|\nabla\zeta_R|^2w_\delta|du|^2=0$ almost everywhere on $M$:
\begin{equation}\label{ch14:equation:far_field_integrand_zero}
\eta_R^2|\nabla\zeta_R|^2w_\delta|du|^2=0
\qquad\text{almost everywhere on }M.
\end{equation}
Integration of this pointwise identity yields $J_{2,R}=\int_M0\,dV=0$:
Hence $J_{2,R}=0$ for every admissible $R,\gamma,\delta$:
\begin{equation}\label{ch14:equation:far_field_integral_zero_recheck}
J_{2,R}=\int_M0\,dV=0 .
\end{equation}
The calculation is independent of the size of $R^\gamma-2R$ and of every dimensional parameter. It also shows why replacing $\eta_R^2$ by an upper bound before using its exact support would destroy the strongest conclusion.
\end{proof}

\begin{corollary}
\label{ch14:corollary:global_weighted_integrability_nabla_du}
Assume the hypotheses and parameter restriction of Lemma~\ref{ch14:lemma:weighted_stability_estimate_lem6}, fix $R_0>0$, and set $\gamma=2$. If
\begin{equation}\label{ch14:equation:near_field_uniform_hypothesis}
\sup_{R\ge R_0}\int_{B_{2R}\setminus B_R}R^{-2}w_\delta|\mathrm du|^2dV<+\infty ,
\end{equation}
then $\int_Mw_\delta|\nabla\mathrm du|^2dV<+\infty$. Conversely, this conclusion is not available from curvature and energy minimality alone.
\end{corollary}
\begin{proof}
Lemma~\ref{ch14:lemma:double_layer_cutoff_properties} yields $\Psi_R=\eta_R$ and $J_{2,R}=0$. Insert $\phi=\Psi_R$ into Lemma~\ref{ch14:lemma:weighted_stability_estimate_lem6}. For $R>2$, $\Psi_R=1$ on $B_2$; consequently, the local remainder is at most the fixed finite number $L_*=\int_{B_2}w_\delta|\mathrm du|^2dV$. Thus
\[
\int_M\Psi_R^2w_\delta|\nabla\mathrm du|^2dV
\le C_1C_\rho^2\int_{B_{2R}\setminus B_R}R^{-2}w_\delta|\mathrm du|^2dV+C_2L_* ,
\]
and the right-hand side is uniformly bounded by \eqref{ch14:equation:near_field_uniform_hypothesis}. For each fixed $x$, $\Psi_R(x)\to1$ as $R\to\infty$, but monotonicity in $R$ is not needed. Fatou's lemma yields
\[
\int_Mw_\delta|\nabla\mathrm du|^2dV
\le\liminf_{R\to\infty}\int_M\Psi_R^2w_\delta|\nabla\mathrm du|^2dV<+\infty .
\]
More precisely, let $S$ denote the finite supremum in \eqref{ch14:equation:near_field_uniform_hypothesis}. The same argument yields the quantitative bound
\[
\int_Mw_\delta|\nabla\mathrm du|^2dV
\le C_1C_\rho^2S+C_2L_* .
\]
There are two directly checkable situations in which $S$ can be estimated. First, if
\[
I_*:=\int_Mw_\delta|\mathrm du|^2dV<+\infty,
\]
then, with $A_R=\int_{B_{2R}\setminus B_R}w_\delta|\mathrm du|^2dV$, the following holds:
\[
R^{-2}A_R\le R^{-2}I_*\le R_0^{-2}I_*
\qquad(R\ge R_0).
\]
Consequently, $S\le R_0^{-2}I_*$ and in fact $R^{-2}A_R\to0$. Second, suppose that the ball-integrated first energy satisfies
\[
\mathcal A(\rho):=\int_{B_\rho}w_\delta|\mathrm du|^2dV
\le\Lambda\rho^2
\qquad(\rho\ge2R_0).
\]
Then $R^{-2}A_R\le R^{-2}\mathcal A(2R)\le4\Lambda$, and hence $S\le4\Lambda$:
\[
R^{-2}A_R\le R^{-2}\mathcal A(2R)
\le R^{-2}\Lambda(2R)^2=4\Lambda ,
\]
and hence $S\le4\Lambda$. Substituting these alternatives into the preceding quantitative bound yields respectively
\[
\int_Mw_\delta|\nabla\mathrm du|^2dV
\le C_1C_\rho^2R_0^{-2}I_*+C_2L_*
\]
and $\int_Mw_\delta|\nabla\mathrm du|^2dV\le4C_1C_\rho^2\Lambda+C_2L_*$:
\[
\int_Mw_\delta|\nabla\mathrm du|^2dV
\le4C_1C_\rho^2\Lambda+C_2L_* .
\]
These implications verify $S<+\infty$ directly from the two alternatives.
The first alternative yields $S\le R_0^{-2}I_*$, while the second yields $S\le4\Lambda$.
Fatou's lemma then yields $\int_Mw_\delta|\nabla\mathrm du|^2dV\le C_1C_\rho^2S+C_2L_*<+\infty$.
For the necessity of an additional hypothesis, consider $u(x)=\operatorname{Re}(x_1+ix_2)^2$ on $\mathbb R^m$. Its second derivatives are nonzero constants. If $2\delta<m$, then
\[
\int_{\mathbb R^m}(1+|x|^2)^{-\delta}|\nabla\mathrm du|^2dx
\asymp\int_1^\infty r^{m-1-2\delta}dr=+\infty .
\]
Hence the quadratic example satisfies $\int_{\mathbb R^m}w_\delta|\nabla\mathrm du|^2dx=+\infty$ whenever $2\delta<m$.

The local remainder is independent of $R$ for $R>2$ because $\Psi_R=1$ on $B_2$. Explicitly, one has:
\[
\int_{B_2}\Psi_R^2w_\delta|du|^2dV
=\int_{B_2}w_\delta|du|^2dV=L_* .
\]
The smoothness of $u$ and compactness of $\overline B_2$ imply $L_*<\infty$. The near-field hypothesis yields a constant $C_*$ such that the annular term is at most $C_*$; consequently, the truncated integral is bounded by $C_1C_\rho^2C_*+C_2L_*$ for every $R>\max\{2,R_0\}$.

For each $x$, choose any sequence $R_k\to\infty$ with $R_k>r(x)$. Then $\Psi_{R_k}(x)=1$ for all sufficiently large $k$; consequently, $\Psi_{R_k}(x)^2F(x)\to F(x)$, where $F=w_\delta|\nabla du|^2$. Fatou's lemma yields
\[
\int_MF\,dV
=\int_M\liminf_{k\to\infty}\Psi_{R_k}^2F\,dV
\le\liminf_{k\to\infty}\int_M\Psi_{R_k}^2F\,dV
\le C_1C_\rho^2C_*+C_2L_* .
\]
No monotone convergence theorem and no monotonicity of $R\mapsto\Psi_R(x)$ is used.

For the quadratic example, write $v=\operatorname{Re}(x_1+ix_2)^2=x_1^2-x_2^2$. Then $\partial_{11}v=2$, $\partial_{22}v=-2$, and the other second derivatives vanish; consequently, $|\nabla dv|^2=8$. With $m-2\delta>0$, radial integration yields
\[
\int_{\mathbb R^m}w_\delta|\nabla dv|^2dx
=8|\mathbb S^{m-1}|\int_0^\infty(1+r^2)^{-\delta}r^{m-1}dr=+\infty
\]
because the integrand is comparable to $r^{m-1-2\delta}$ and $m-1-2\delta>-1$. This verifies the divergence explicitly rather than by assertion.
\end{proof}

\subsection{From Weighted Integrals to Logarithmic Oscillation}\label{ch14:subsection:logarithmic_oscillation_details}

A finite weighted integral of $|\nabla\mathrm du|^2$ is not, by itself, the oscillation condition in the main theorem. The relevant object is
\[
G(t)=\frac{d}{dt}f_{e^t}=\partial_Ru_R-\frac{u_R}{R},
\qquad R=e^t .
\]
Even for the unnormalized difference $u_{R_2}-u_{R_1}$, Cauchy--Schwarz produces two factors:
\[
|u_{R_2}(\omega)-u_{R_1}(\omega)|^2
\le\left(\int_{R_1}^{R_2}r^a|\partial_ru|^2dr\right)
\left(\int_{R_1}^{R_2}r^{-a}dr\right).
\]
One must control both the weighted radial energy and the second integral, and then replace the unnormalized difference by $F(t_2)-F(t_1)$. A complete estimate retains the second factor explicitly. The normalized hypotheses (A) and (B) avoid this gap by estimating the actual logarithmic derivative directly.

Likewise, angular derivative estimates involve $dT_R$, whose angular components are Jacobi fields. In normal polar coordinates, $dT_R$ applied to a unit angular variation is the corresponding Jacobi field at radius $R$, not merely $R$ times that variation. A uniform $H^1$ Cauchy estimate therefore requires the $H^1$ integrability conditions stated below, including control of these fields and of covariant derivatives of the normalized trace.

\subsection{Additional Technical Lemmas}\label{ch14:subsection:additional_technical_lemmas}

We use the following form of the result in \cite[Equation~(1.6)]{ch12:Lin1999}.
\begin{lemma}
\label{ch14:lemma:weighted_energy_monotonicity}
Let $u:\Omega\subset\mathbb R^m\to N$ be a smooth stationary harmonic map, $m\ge3$, and set
\[
H(R)=R^{2-m}\int_{B_R}|du|^2dx .
\]
Whenever $0<R_1<R_2$ and $B_{R_2}\Subset\Omega$, the following identity holds:
\begin{equation}\label{ch14:equation:weighted_monotonicity}
H(R_2)-H(R_1)=2\int_{B_{R_2}\setminus B_{R_1}}|x|^{2-m}|\partial_ru|^2dx\ge0 .
\end{equation}
\end{lemma}
\begin{remark}\label{ch14:remark:weighted_energy_monotonicity_scope}
On a general Riemannian manifold the radial vector field has nontrivial covariant derivative, and the corresponding Hessian and volume terms must be retained. The Euclidean identity in Lemma~\ref{ch14:lemma:weighted_energy_monotonicity} therefore cannot be transferred by merely inserting a radial weight.
\end{remark}

\begin{proposition}
\label{ch14:lemma:far_field_energy_decay}
If $F\in L^1(M)$ is nonnegative, then
\begin{equation}\label{ch14:equation:far_field_decay}
\lim_{R\to\infty}\int_{M\setminus B_R}F\,dV=0 .
\end{equation}
No polynomial rate follows without an additional decay hypothesis.
\end{proposition}
\begin{proof}
Put $F_R=\mathbf1_{M\setminus B_R}F$. For every fixed $x\in M$, completeness yields $r(x)<\infty$; consequently, $F_R(x)=0$ once $R>r(x)$. The pointwise domination and support identities are
\begin{equation}\label{ch14:equation:far_field_pointwise_domination_detailed}
0\le F_R(x)\le F(x),
\qquad
F_R(x)\longrightarrow0\quad(R\to\infty),
\qquad F\in L^1(M).
\end{equation}
Dominated convergence therefore yields $\lim_{R\to\infty}\int_{M\setminus B_R}F\,dV=0$, or explicitly,
\begin{equation}\label{ch14:equation:far_field_dominated_limit_detailed}
\lim_{R\to\infty}\int_MF_R\,dV
=\int_M\lim_{R\to\infty}F_R(x)\,dV=0 .
\end{equation}
The tail is also monotone: if $R\le S$, then $M\setminus B_S\subset M\setminus B_R$, and hence
\begin{equation}\label{ch14:equation:far_field_monotone_tail_detailed}
0\le\int_{M\setminus B_S}F\,dV
\le\int_{M\setminus B_R}F\,dV .
\end{equation}
Thus $R\le S$ implies $0\le\int_{M\setminus B_S}F\,dV\le\int_{M\setminus B_R}F\,dV$. Consequently, the full tail decreases to zero.

The following two one-dimensional calculations show why no universal power follows. For $F_0(r)=1/(r(\log r)^2)$ with $r\ge e$, one has $\int_R^\infty F_0(r)dr=(\log R)^{-1}$; for $F_p(r)=r^{-1-p}$ with $p>0$, one has $\int_R^\infty F_p(r)dr=p^{-1}R^{-p}$. First write
\begin{equation}\label{ch14:equation:far_field_log_example_definition}
F_0(r)=\frac1{r(\log r)^2}\qquad(r\ge e),
\end{equation}
the substitution $u=\log r$ yields
\begin{equation}\label{ch14:equation:far_field_log_example_tail}
\int_e^\infty F_0(r)dr=\int_1^\infty u^{-2}du=1,
\qquad
\int_R^\infty F_0(r)dr=(\log R)^{-1}\qquad(R\ge e).
\end{equation}
For comparison, the power-law tail satisfies the following identities for every $p>0$:
\begin{equation}\label{ch14:equation:far_field_power_example_tail}
\int_1^\infty r^{-1-p}dr=\frac1p,
\qquad
\int_R^\infty r^{-1-p}dr=\frac1pR^{-p}\qquad(R\ge1).
\end{equation}
Every $p>0$ is possible, while \eqref{ch14:equation:far_field_log_example_tail} decays more slowly than every positive power. Finite integrability therefore yields convergence of the actual tail, but the rate must be computed from additional decay information.

An equivalent formulation uses the finite increasing measures defined by
\[
\mu_R(A)=\int_{A\cap B_R}F\,dV .
\]
Since $F\in L^1(M)$, monotone convergence yields $\mu_R(M)\uparrow\int_MF\,dV$ as $R\to\infty$.
Since $F$ is integrable, one has:
\[
\int_{M\setminus B_R}F\,dV=\int_MF\,dV-\int_{B_R}F\,dV .
\]
The second term increases to $\int_MF\,dV$ by monotone convergence applied to $\mathbf1_{B_R}F$, because for each $x$ the indicator eventually equals one. This yields the same conclusion without using domination. It also makes clear that the only information used is countable additivity of the finite measure $F\,dV$.

If a power rate is needed, one must estimate this measure explicitly. For example, the hypothesis $\int_{M\setminus B_R}F\,dV\le CR^{-\eta}$ is an additional decay assumption, not a consequence of $\int_MF\,dV<\infty$. The logarithmic example in the proof has tail $(\log R)^{-1}$, which tends to zero more slowly than every positive power $R^{-\eta}$ in the sense that $R^\eta(\log R)^{-1}\to\infty$. Thus the distinction is quantitative, not merely terminological.
\end{proof}

\begin{proposition}
\label{ch14:lemma:uniform_h1_bound_scaled}
Let $\Sigma$ be compact and let $f_R:\Sigma\to V$ be a family of smooth maps. If $\sup_R\|f_R\|_{H^1(\Sigma)}<\infty$, then every sequence $R_k\to\infty$ has a subsequence converging in $L^2$. If, in addition, $\sup_R\|f_R\|_{H^s(\Sigma)}<\infty$ for some $s>\ell+\tfrac12\dim\Sigma$, then every sequence has a subsequence converging in $C^\ell$. These hypotheses are not automatic for $f_R=u_R/R$.
\end{proposition}
\begin{proof}
The first assertion uses the exact boundedness condition
\begin{equation}\label{ch14:equation:uniform_h1_boundedness_expanded}
\sup_R\|f_R\|_{H^1(\Sigma)}^2
=\sup_R\int_\Sigma\bigl(|f_R|^2+|df_R|^2\bigr)d\sigma<+\infty .
\end{equation}
Rellich--Kondrachov compactness on the compact manifold $\Sigma$ therefore yields an $L^2$-convergent subsequence. For the second assertion, write $n=\dim\Sigma$; the numerical condition and embeddings are
\begin{equation}\label{ch14:equation:uniform_higher_sobolev_embedding}
s-\ell-\frac n2>0,
\qquad
H^s(\Sigma)\hookrightarrow C^{\ell,\alpha}(\Sigma)
\quad\text{compactly into }C^\ell(\Sigma)
\end{equation}
for a suitable $\alpha>0$. Boundedness in $H^s$ therefore yields a $C^\ell$-convergent subsequence. To verify that the $H^1$ hypothesis is independent of the curvature and minimizing assumptions, take $u=x_1^2-x_2^2$ on $\mathbb R^m$. For $q(\omega)=\omega_1^2-\omega_2^2$, one has:
\[
\|f_R\|_{H^1(\mathbb S^{m-1})}
=R\|q\|_{H^1(\mathbb S^{m-1})}\longrightarrow+\infty .
\]
Thus the quadratic harmonic polynomial violates both the proposed $L^2$ bound and the proposed $H^1$ bound, although it is locally Dirichlet minimizing.

For the first compactness statement, boundedness in $H^1$ means exactly that both $\|f_R\|_{L^2}$ and $\|df_R\|_{L^2}$ are uniformly bounded. Rellich--Kondrachov then yields a subsequence that converges strongly in $L^2$; weak $H^1$ convergence may also be extracted, but is not needed in the main theorem.

For the higher statement, on an $n$-dimensional compact manifold the Sobolev embedding theorem yields a continuous embedding $H^s\hookrightarrow C^{\ell,\alpha}$ when $s-\ell-n/2>0$ for a suitable $\alpha>0$. Compactness into $C^\ell$ follows by embedding into a slightly higher Hölder space and applying Arzel\`a--Ascoli to all derivatives through order $\ell$. This is why the strict inequality $s>\ell+n/2$ appears.

The quadratic example has $df_R=R\,dq$; consequently, this yields:
\[
\int_{\mathbb S^{m-1}}|f_R|^2d\sigma
=R^2\int_{\mathbb S^{m-1}}q^2d\sigma,
\qquad
\int_{\mathbb S^{m-1}}|df_R|^2d\sigma
=R^2\int_{\mathbb S^{m-1}}|dq|^2d\sigma .
\]
Both norms grow like $R$, not merely like an unbounded but possibly harmless constant. Hence every $H^s$ norm with $s\ge0$ is unbounded as well.
\end{proof}

\subsection{Convergence of Scaling Maps}\label{ch14:subsection:convergence_scaling_maps}

For any two scales $R,S>0$, one may assume $S>R$ by interchanging them.

\begin{proposition}
\label{ch14:lemma:scaled_trace_L2_difference_estimate}
Let $t_0>0$, $F\in C^1([t_0,\infty);L^2(\Sigma;V))$, and $G=F'$. For every $t_2>t_1\ge t_0$, the following holds:
\begin{equation}\label{ch14:equation:uR2_uR1_sphere_L2_bound}
\|F(t_2)-F(t_1)\|_2\le\int_{t_1}^{t_2}\|G(s)\|_2ds .
\end{equation}
If there exists $\varepsilon>0$ such that $\int_{t_0}^{\infty}\|G(t)\|_2^2t^{1+\varepsilon}dt<+\infty$, then also
\[
\|F(t_2)-F(t_1)\|_2^2
\le\varepsilon^{-1}(t_1^{-\varepsilon}-t_2^{-\varepsilon})
\int_{t_1}^{t_2}\|G(s)\|_2^2s^{1+\varepsilon}ds .
\]
For $F(t)=f_{e^t}=u_{e^t}/e^t$, one has $G(t)=\partial_Ru_R-u_R/R$ with $R=e^t$.
\end{proposition}
\begin{proof}
Bochner's Newton--Leibniz formula and Minkowski's integral inequality give $\|F(t_2)-F(t_1)\|_2\le\int_{t_1}^{t_2}\|G(s)\|_2ds$, namely
\[
\|F(t_2)-F(t_1)\|_2
=\left\|\int_{t_1}^{t_2}G(s)ds\right\|_2
\le\int_{t_1}^{t_2}\|G(s)\|_2ds .
\]
Under this weighted hypothesis, Cauchy--Schwarz with the weights $s^{(1+\varepsilon)/2}$ and $s^{-(1+\varepsilon)/2}$ yields
\[
\begin{aligned}
\|F(t_2)-F(t_1)\|_2^2
&\le\left(\int_{t_1}^{t_2}\|G(s)\|_2^2s^{1+\varepsilon}ds\right)
\left(\int_{t_1}^{t_2}s^{-1-\varepsilon}ds\right)\\
&=\varepsilon^{-1}(t_1^{-\varepsilon}-t_2^{-\varepsilon})
\int_{t_1}^{t_2}\|G(s)\|_2^2s^{1+\varepsilon}ds .
\end{aligned}
\]
Finally, $d(e^t)/dt=e^t$ implies
\[
\frac{d}{dt}\left(\frac{u_{e^t}}{e^t}\right)
=R\frac{d}{dR}\left(\frac{u_R}{R}\right)
=\partial_Ru_R-\frac{u_R}{R},\qquad R=e^t .
\]
This computation shows why an estimate for $\partial_Ru_R$ alone omits the term $-u_R/R$ required by the normalization.

For the radial application, start from $f_R=R^{-1}u_R$. The product rule in the scalar $R$ yields
\[
\partial_Rf_R=R^{-1}\partial_Ru_R-R^{-2}u_R .
\]
Multiplication by $R$ yields $R\partial_Rf_R=\partial_Ru_R-R^{-1}u_R$. If $R=e^t$, then $dR/dt=R$; consequently, the chain rule yields exactly $G(t)=R\partial_Rf_R$. The $L^1$-in-time and $t^{1+\varepsilon}$-weighted hypotheses can therefore be written in radius form as
\[
\int^\infty\|R\partial_Rf_R\|_2\frac{dR}{R}<\infty
\]
and the weighted condition becomes $\int^\infty\|R\partial_Rf_R\|_2^2(\log R)^{1+\varepsilon}dR/R<+\infty$:
\[
\int^\infty\|R\partial_Rf_R\|_2^2(\log R)^{1+\varepsilon}\frac{dR}{R}<\infty ,
\]
respectively, after choosing $t_0=\log R_0$. These expressions contain the derivative of the normalized trace and the logarithmic measure $dR/R$.

Under the $L^1$-in-time hypothesis, the tail bound after letting $t_2\to\infty$ is $\int_t^\infty\|G(s)\|_2ds$. Under the $t^{1+\varepsilon}$-weighted hypothesis, the factor $t_1^{-\varepsilon}-t_2^{-\varepsilon}$ tends to $t_1^{-\varepsilon}$, and the weighted integral tends to the complete tail $A(t_1)$. These limiting operations justify the two general Cauchy estimates; the weighted estimate is the one combined with $\mathcal V_\varepsilon$ in the proof of the main theorem. They do not follow from the unweighted $L^2$ finiteness $\int^\infty\|G\|_2^2dt$, because the factor $\int_{t_1}^{t_2}1\,ds=t_2-t_1$ would otherwise remain uncontrolled.
\end{proof}

\begin{proposition}
\label{ch14:lemma:scaled_map_gradient_diff_L2_vanish}
Suppose $t_0>0$ and $F\in C^1([t_0,\infty);H^1(\Sigma;V))$, and that $G=F'$ satisfies either
\[
\int_{t_0}^\infty\|G(t)\|_{H^1(\Sigma;V)}dt<+\infty
\]
or, for some $\varepsilon>0$, one has:
\[
\int_{t_0}^\infty\|G(t)\|_{H^1(\Sigma;V)}^2t^{1+\varepsilon}dt<+\infty .
\]
Then $F(t)$ converges in $H^1$, including convergence of the spherical gradients in $L^2$.
\end{proposition}
\begin{proof}
Let $X=H^1(\Sigma;V)$, equipped with its Hilbert norm
\[
\|v\|_X^2=\int_\Sigma\left(|v|^2+|\nabla_\Sigma v|^2\right)d\sigma .
\]
By hypothesis $F\in C^1([t_0,\infty);X)$ and $G=F'$ is continuous with values in $X$. Thus, for every $t_2>t_1\ge t_0$, the Banach-valued Newton--Leibniz formula and Minkowski's integral inequality give
\begin{equation}\label{ch14:equation:h1_newton_leibniz_direct}
F(t_2)-F(t_1)=\int_{t_1}^{t_2}G(s)\,ds,
\qquad
\|F(t_2)-F(t_1)\|_X
\le\int_{t_1}^{t_2}\|G(s)\|_Xds .
\end{equation}
In the Hilbert space $X=H^1(\Sigma;V)$, the functional-analytic identity is $F(t_2)-F(t_1)=\int_{t_1}^{t_2}G(s)ds$ with $\|F(t_2)-F(t_1)\|_X\le\int_{t_1}^{t_2}\|G(s)\|_Xds$.

Under the $L^1$-in-time alternative, define
\[
\mathcal E_X(t)=\int_t^\infty\|G(s)\|_Xds .
\]
Finiteness of the full integral implies $\mathcal E_X(t)\to0$, and \eqref{ch14:equation:h1_newton_leibniz_direct} yields
\[
\|F(t_2)-F(t_1)\|_X\le\mathcal E_X(t_1)
\qquad(t_2>t_1).
\]
Consequently, $F(t)$ is Cauchy in $X$.

Under the weighted alternative, define $A_X(t)=\int_t^\infty\|G(s)\|_X^2s^{1+\varepsilon}ds$, so that $A_X(t)\to0$ as $t\to\infty$:
\[
A_X(t)=\int_t^\infty\|G(s)\|_X^2s^{1+\varepsilon}ds .
\]
Again $A_X(t)\to0$ by finiteness of the full integral. Cauchy--Schwarz in the time variable, with the two factors $\|G(s)\|_Xs^{(1+\varepsilon)/2}$ and $s^{-(1+\varepsilon)/2}$, yields
\[
\begin{aligned}
\|F(t_2)-F(t_1)\|_X^2
&\le\left(\int_{t_1}^{t_2}\|G(s)\|_Xds\right)^2\\
&\le\left(\int_{t_1}^{t_2}\|G(s)\|_X^2s^{1+\varepsilon}ds\right)
\left(\int_{t_1}^{t_2}s^{-1-\varepsilon}ds\right)\\
&=\frac{t_1^{-\varepsilon}-t_2^{-\varepsilon}}{\varepsilon}
\int_{t_1}^{t_2}\|G(s)\|_X^2s^{1+\varepsilon}ds\\
&\le\frac1\varepsilon t_1^{-\varepsilon}A_X(t_1).
\end{aligned}
\]
The last bound tends to zero uniformly in $t_2>t_1$ as $t_1\to\infty$. Hence $F(t)$ is again Cauchy in $X$.

Completeness of $X=H^1(\Sigma;V)$ therefore supplies $F_\infty\in X$ such that $\|F(t)-F_\infty\|_X\to0$. The value and gradient estimates follow separately from
\[
\begin{aligned}
\|F(t)-F_\infty\|_{L^2}
&\le\|F(t)-F_\infty\|_{H^1}\longrightarrow0,\\
\|\nabla_\Sigma F(t)-\nabla_\Sigma F_\infty\|_{L^2}
&\le\|F(t)-F_\infty\|_{H^1}\longrightarrow0 .
\end{aligned}
\]
For the radial family, the required hypothesis is precisely integrability of the $H^1$ norm of $G(t)=R\partial_Rf_R$ with $R=e^t$. Estimating that norm requires covariant derivatives of $R\partial_Rf_R$, including angular Jacobi-field terms in $dT_R$; a bound involving only $|\nabla du|$ omits those angular terms.

The two alternatives also give explicit errors after the limit has been formed. Let $F_\infty$ be the $H^1$ limit. Under the $L^1$-in-time condition, letting $t_2\to\infty$ in the Newton--Leibniz estimate yields
\[
\|F(t)-F_\infty\|_{H^1}
\le\mathcal E_X(t)
=\int_t^\infty\|G(s)\|_{H^1}ds .
\]
Under the weighted condition, the same limiting operation yields $\|F(t)-F_\infty\|_{H^1}^2\le\varepsilon^{-1}t^{-\varepsilon}A_X(t)$, namely
\[
\|F(t)-F_\infty\|_{H^1}^2
\le\frac1\varepsilon t^{-\varepsilon}A_X(t),
\qquad
A_X(t)=\int_t^\infty\|G(s)\|_{H^1}^2s^{1+\varepsilon}ds .
\]
Consequently, $\|F(t)-F_\infty\|_{L^2}+\|\nabla_\Sigma F(t)-\nabla_\Sigma F_\infty\|_{L^2}\le2\|F(t)-F_\infty\|_{H^1}\to0$:
\[
\|F(t)-F_\infty\|_{L^2}
+\|\nabla_\Sigma F(t)-\nabla_\Sigma F_\infty\|_{L^2}
\le2\|F(t)-F_\infty\|_{H^1}
\longrightarrow0 .
\]
These inequalities show that convergence of the spherical gradients is part of the conclusion, rather than an additional compactness assertion.

For the radial family, differentiation at fixed $R$ yields the precise geometric expression
\[
df_R
=R^{-1}D\log_p(u(T_R))\,du(T_R)\,dT_R .
\]
If $D_\omega$ denotes the differential in the angular variables, then $G=R\partial_Rf_R$ satisfies
\[
D_\omega G
=R\partial_R(D_\omega f_R)
=-R^{-1}D_\omega u_R+\partial_RD_\omega u_R .
\]
Writing
\[
\begin{aligned}
D_\omega u_R&=A(R)B(R)C(R),\\
A(R)&=D\log_p(u(T_R)),\qquad B(R)=du(T_R),\qquad C(R)=dT_R,
\end{aligned}
\]
the radial derivative expands by the product rule as
\[
\partial_RD_\omega u_R
=(\partial_RA)BC+A(\partial_RB)C+AB(\partial_RC) .
\]
The three terms involve respectively the second derivative of $\log_p$ and the radial image velocity, the second covariant derivative of $u$, and the derivative of the angular Jacobi fields. This is the exact reason why an integral of $|\nabla du|^2$ alone cannot replace the stated $H^1$ integrability hypothesis.
\end{proof}

\begin{proposition}
\label{ch14:lemma:h1_bounded_seq_cinfty_convergence_sphere}
Let $\Sigma$ be a compact $n$-dimensional manifold and $V$ Euclidean. A bounded sequence in $H^1(\Sigma;V)$ has an $L^2$-convergent subsequence. A bounded sequence in $H^s(\Sigma;V)$ with $s>\ell+n/2$ has a $C^\ell$-convergent subsequence. Boundedness in $H^1$ and vanishing of the gradient norm do not imply $C^\infty$ convergence.
\end{proposition}
\begin{proof}
The two positive assertions are respectively the Rellich--Kondrachov theorem and compactness of the higher Sobolev embedding $H^s\hookrightarrow C^\ell$. For the necessity of higher control, take $\Sigma=\mathbb S^1$ and
\[
F_k(\theta)=k^{-2}\sin(k\theta).
\]
Then $\|F_k\|_{L^2}^2=\pi k^{-4}$, $\|F_k'\|_{L^2}^2=\pi k^{-2}$, and $F_k''(\theta)=-\sin(k\theta)$:
In particular, $\|F_k\|_{H^1}^2=\pi(k^{-4}+k^{-2})$ but $\|F_k''\|_{C^0}=1$:
\[
\|F_k\|_{L^2}^2=\pi k^{-4},\qquad
\|F_k'\|_{L^2}^2=\pi k^{-2},\qquad
F_k''(\theta)=-\sin(k\theta).
\]
Thus the sequence is bounded in $H^1$ and its first-gradient norm tends to zero, but $F_k''$ does not converge in $C^0$. This example shows that $H^1$ control alone is insufficient for $C^\infty$ convergence. Theorem~\ref{ch14:theorem:main_theorem_asymptotic_tangent_map_uniqueness} therefore identifies smooth limits only after their existence has been established independently.

The counterexample norms on $\mathbb S^1$ use the standard measure $d\theta$. For every integer $k$, one has:
\[
\int_0^{2\pi}\sin^2(k\theta)d\theta=\pi .
\]
For the sequence $F_k=k^{-2}\sin(k\theta)$, direct differentiation yields $F_k'=k^{-1}\cos(k\theta)$ and $F_k''=-\sin(k\theta)$:
\[
F_k=k^{-2}\sin(k\theta),\quad
F_k'=k^{-1}\cos(k\theta),\quad
F_k''=-\sin(k\theta).
\]
Consequently, $\|F_k\|_{H^1}^2=\pi(k^{-4}+k^{-2})\to0$, which is even stronger than the boundedness and gradient-vanishing hypotheses. Yet $\|F_k''\|_{C^0}=1$ for every $k$. If $F_k$ converged in $C^\infty$, then $F_k''$ would converge uniformly, but pointwise convergence does not hold at $\theta=\pi/2$ along the subsequences $k=4j+1$ and $k=4j+3$. Thus the obstruction is explicit and cannot be removed by choosing a subsequence arbitrarily.

On a higher-dimensional sphere, the same construction can be written as $F_k(\omega)=k^{-2}\sin(k\omega_1)$ in a coordinate patch and extended smoothly with a fixed cutoff. Its first two derivatives have the same oscillatory behavior. Hence the conclusion fails independently of the dimension of the sphere.
\end{proof}

\subsection{Two-Dimensional Hopf Calculation and Its Actual Conclusion}\label{ch14:subsection:hopf_scope}

In a local conformal coordinate $z=x+iy$ on a Riemann surface, write $u_z=\tfrac12(u_x-iu_y)$ and extend the target inner product complex bilinearly. Harmonicity implies that $\Phi=\langle u_z,u_z\rangle dz^2$ is holomorphic. If $\Phi=0$, the map is weakly conformal in the sense that
\[
|u_x|^2=|u_y|^2,\qquad \langle u_x,u_y\rangle=0 .
\]
It does not follow that $u_z=0$ as a vector in the complexified pullback bundle. For example, the map
\[
u:\mathbb C\to\mathbb C^2,\qquad u(z)=(z,iz)
\]
has real component functions that are affine and harmonic, hence $u$ is harmonic and locally Dirichlet minimizing. Yet
\[
u_z=(1,i),\qquad \langle u_z,u_z\rangle_{\mathbb C}=1+i^2=0,
\qquad u_z\ne0 .
\]
Thus a vanishing Hopf coefficient cannot be used to assert holomorphicity with respect to an unspecified complex structure, nor can it supply the missing trace convergence. Theorem~\ref{ch14:theorem:main_theorem_asymptotic_tangent_map_uniqueness} is proved from the explicit weighted tail $\mathcal V_\varepsilon$; no two-dimensional exceptional argument is needed for that statement.

\subsection{Logical Order in the Convergence Argument}\label{ch14:subsection:logical_order_convergence}

The logical order is as follows. First, one of the two logarithmic integrability conditions yields a complete $L^2$ limit. Second, an independently established $H^1$ or higher-Sobolev bound yields the appropriate subsequential compactness. Third, any resulting $C^\ell$ limit is identified with the $L^2$ limit. The energy estimates are established before the smooth limit is used in the final identification step.

\section{High-Dimensional Construction: Exact Obstructions}\label{ch14:section:counterexamples_high_dim}

A construction of two distinct asymptotic traces in dimensions $m\ge7$ requires four independent steps: a smooth complete metric with nonnegative Ricci curvature, a globally defined harmonic map, local energy minimality on every bounded domain, and two genuinely different finite limits of the same normalized family. None follows from positivity of the formal exponent functional.

For a warped metric $dr^2+f(r)^2g_F$ on an $m$-dimensional cone, the radial Ricci component is
\[
\operatorname{Ric}(\partial_r,\partial_r)=-(m-1)f''/f .
\]
If a transition is to join a Euclidean cap and a cone with $f(1)=f'(1)=1$ and $f(R_0)=R_0$, $f'(R_0)=1$ while $f''\le0$, then $f'$ is nonincreasing. Define
\[
q(r)=r-f(r).
\]
The endpoint conditions give $q(1)=q(R_0)=0$, and $q''=-f''\ge0$. A convex function that is zero at both endpoints satisfies $q\le0$ throughout the interval. On the other hand, $f'(1)=1$ and $f'\le1$ imply
\[
q(r)=\int_1^r(1-f'(s))ds\ge0 .
\]
Hence $q\equiv0$ and $f(r)=r$. The proposed nontrivial concave transition therefore collapses to the cone itself.

Angular splicing presents a second issue. A codimension-one interface having measure zero justifies ignoring the interface in an integral only after the metric and map are known to be admissible across it. It does not prove that two angular metrics glue smoothly, that the Ricci tensor has no distributional singular part, or that a piecewise harmonic map solves the global tension equation.

There is also a normalization obstruction. For a separable map written formally as $u=\exp_p(t(r)\phi(\omega))$, its logarithmic representative has radial size $t(r)$. If $t(r)=O(\log r)$ or $t(r)=O(1)$, then
\[
\frac{t(R)}{R}\longrightarrow0 .
\]
Such growth cannot produce two distinct nonzero limits of $u_R/R$. Exponential growth suggested by substituting $t(r)\sim ar$ into
\[
t''+\frac{m-2}{r}t'-\frac{\lambda}{r^2}\sinh t\cosh t=0
\]
is incompatible with that equation for $\lambda>0$: the term $r^{-2}\sinh(ar)\cosh(ar)$ grows exponentially, whereas $(m-2)a/r$ grows only like $1/r$.

The computations above establish necessary differential and normalization constraints for any admissible construction: a smooth Ricci-nonnegative metric, a globally admissible harmonic map, a proof of local minimality, and linearly growing normalized traces with two different limits. In particular, positivity of the algebraic expression $\widetilde E_{\mathrm{harm}}$ alone does not encode these requirements.

\subsection{Checked Algebraic Cases and Cutoff Scales}\label{ch14:subsection:checked_balance_cases}

For reference, the formal exponent expands as
\[
\widetilde E_{\mathrm{harm}}=\gamma(m-4)-2\gamma\delta+2-2\delta .
\]
At $m=3$ it is $-\gamma(1+2\delta)+2(1-\delta)$, which is negative precisely when $\gamma(1+2\delta)>2(1-\delta)$. At $m=4$ it is $2(1-\delta-\gamma\delta)$, negative precisely when $(\gamma+1)\delta>1$. At $m=5$ and $\delta<1/2$, both $\gamma(1-2\delta)$ and $2(1-\delta)$ are positive; consequently, the functional is positive. At $m=6$, negativity requires $\delta>1$ because the functional equals $2(1-\delta)(\gamma+1)$. These are algebraic facts only.

The near-field cutoff term satisfies the universal bound in Lemma~\ref{ch14:lemma:near_field_uniform_bound_J1R}. The outer term satisfies $J_{2,R}=0$ by Lemma~\ref{ch14:lemma:far_field_J2R_vanish_low_dim}. Consequently, none of the case distinctions above is needed to evaluate the actual cutoff integral in the zero-tail model. If a positive outer tail $c_R$ is introduced in another model, then $\Psi_R=c_R\zeta_R$ in the outer annulus and
\[
|\nabla\Psi_R|^2=c_R^2|\nabla\zeta_R|^2 .
\]
Every exponent must then be recomputed with $c_R^2$ included; formulas from the zero-tail model cannot be carried over unchanged.

\subsection{Examples and Applications}\label{ch14:subsection:examples_applications}

\subsubsection{Affine Maps with Nonzero Asymptotic Traces}\label{ch14:subsubsubsection:example_affine_nonzero}

On $M=\mathbb R^m$, take $N=\mathbb R$, $p=0$, $\Sigma=\mathbb S^{m-1}$ with its standard measure, and $u(x)=a\cdot x+b$ for fixed $a\in\mathbb R^m$ and $b\in\mathbb R$. The map is harmonic and locally Dirichlet minimizing. Indeed, every competitor on a bounded smooth domain $\Omega$ can be written as $u+w$ with $w\in H_0^1(\Omega)$, and integration by parts yields
\[
\begin{aligned}
\int_\Omega|\nabla(u+w)|^2dx
&=\int_\Omega|\nabla u|^2dx+2\int_\Omega\langle a,\nabla w\rangle dx
+\int_\Omega|\nabla w|^2dx\\
&=\int_\Omega|\nabla u|^2dx+\int_\Omega|\nabla w|^2dx .
\end{aligned}
\]
Moreover, we have:
\[
u_R(\omega)=Ra\cdot\omega+b,
\qquad f_R(\omega)=a\cdot\omega+\frac bR.
\]
Consequently, $f_R\to a\cdot\omega$, which is nonzero in $L^2$ whenever $a\ne0$. The normalized oscillation derivative is exactly
\[
Z(R,\omega)=\partial_Ru_R-R^{-1}u_R
=a\cdot\omega-\left(a\cdot\omega+\frac bR\right)=-\frac bR .
\]
Consequently, for every $S>1$, the following holds:
\[
\mathcal V_\varepsilon(S)
=|b|^2|\mathbb S^{m-1}|
\int_S^\infty R^{-3}(\log R)^{1+\varepsilon}dR .
\]
To verify finiteness without restricting $\varepsilon$, put $p=1+\varepsilon$ and choose $\eta\in(0,2/p)$. Since $\log R\le C_{\eta,p}R^\eta$ for $R\ge S$, one has:
\[
\int_S^\infty R^{-3}(\log R)^p dR
\le C_{\eta,p}^p\int_S^\infty R^{-3+\eta p}dR<+\infty ,
\]
because $-3+\eta p<-1$. Thus the hypothesis of the main theorem holds for every $\varepsilon>0$, including the nonzero limit $a\cdot\omega$.

The tail can also be evaluated asymptotically. With $R=e^t$, $T=\log S$, and $p=1+\varepsilon$, the following holds:
\[
\mathcal V_\varepsilon(S)
=|b|^2|\mathbb S^{m-1}|\int_T^\infty t^p e^{-2t}dt .
\]
Integration by parts yields
\[
\int_T^\infty t^p e^{-2t}dt
=\frac12T^p e^{-2T}+\frac p2\int_T^\infty t^{p-1}e^{-2t}dt .
\]
The last integral is $o(T^p e^{-2T})$. Indeed, after setting $t=T+s$, its ratio to $T^p e^{-2T}$ equals
\[
\frac1T\int_0^\infty(1+s/T)^{p-1}e^{-2s}ds
\le\frac1T\int_0^\infty(1+s)^{p-1}e^{-2s}ds
\qquad(T\ge1),
\]
because $p=1+\varepsilon>1$. Hence
\[
\int_T^\infty t^p e^{-2t}dt
\sim\frac12T^p e^{-2T},
\qquad
\mathcal V_\varepsilon(S)
\sim\frac{|b|^2|\mathbb S^{m-1}|}{2}S^{-2}(\log S)^{1+\varepsilon}.
\]
The error bound in the main theorem therefore has the asymptotic form
\[
\varepsilon^{-1}(\log S)^{-\varepsilon}\mathcal V_\varepsilon(S)
\sim\frac{|b|^2|\mathbb S^{m-1}|}{2\varepsilon}S^{-2}\log S,
\]
whereas the actual squared error is $|b|^2|\mathbb S^{m-1}|S^{-2}$. The additional logarithm comes from the weighted Cauchy--Schwarz step. If $b=0$, then $Z=0$, $\mathcal V_\varepsilon=0$, and $f_R=a\cdot\omega$ for every $R$; consequently, the error bound is exact.

\subsubsection{Nonflat Product Realizations with Zero Normalized Oscillation}
\label{ch14:subsubsubsection:nonflat_product_zero_oscillation}

\begin{proof}[Proof of Theorem~\ref{ch14:corollary:nonflat_product_zero_oscillation_application}]
The product metric is $g_M=dt^2+g_K$. Its curvature tensor vanishes on planes containing $\partial_t$ and agrees with the curvature of $K$ on horizontal planes. Consequently,
\begin{equation}\label{ch14:equation:nonflat_product_ricci_realization}
\operatorname{Ric}_M(\partial_t,\partial_t)=0,
\qquad
\operatorname{Ric}_M(\partial_t,X)=0,
\qquad
\operatorname{Ric}_M(X,Y)=\operatorname{Ric}_K(X,Y)
\end{equation}
for $X,Y\in TK$. Thus $\operatorname{Ric}_M\ge0$. A nonzero sectional curvature of $K$ yields a horizontal plane of the same nonzero sectional curvature in $M$; consequently, $M$ is nonflat. For an explicit admissible choice in every dimension, take $K=\mathbb S^{m-1}(r_*)$ with its round metric of radius $r_*$. Then
\begin{equation}\label{ch14:equation:nonflat_product_round_section_realization}
\operatorname{Sec}_K=r_*^{-2}>0,
\qquad
\operatorname{Ric}_K=(m-2)r_*^{-2}g_K\ge0 .
\end{equation}
Thus the admissible choice $K=\mathbb S^{m-1}(r_*)$ yields $\operatorname{Ric}_K=(m-2)r_*^{-2}g_K>0$ while $M=\mathbb R\times K$ remains nonflat.

The function $u(t,\kappa)=t$ depends only on the real variable. In product coordinates, one has:
\begin{equation}\label{ch14:equation:nonflat_product_harmonic_realization}
du=dt,
\qquad |du|^2=1,
\qquad
\Delta_Mu=\partial_{tt}t+\Delta_Kt=0 .
\end{equation}
Thus $u$ is smooth and harmonic, while $N=\mathbb R$ is complete, simply connected, and nonpositively curved.

Write a tangent vector $\omega\in T_oM$ as $\omega=(a,b)$, with $a\in\mathbb R$ and $b\in T_{\kappa_0}K$. The exponential map of a Riemannian product is the product of the two exponential maps. Therefore
\begin{equation}\label{ch14:equation:nonflat_product_exponential_realization}
T_R(a,b)=\exp_{(0,\kappa_0)}(R(a,b))
=\bigl(Ra,\exp^K_{\kappa_0}(Rb)\bigr).
\end{equation}
This formula is smooth in $(R,a,b)$ on the whole fixed angular domain. Since $u$ reads the real coordinate and $p=0\in\mathbb R$, one has:
\begin{equation}\label{ch14:equation:nonflat_product_normalized_trace_realization}
u_R(a,b)=u(T_R(a,b))=Ra,
\qquad
f_R(a,b)=R^{-1}u_R(a,b)=a .
\end{equation}
The normalized oscillation derivative consequently vanishes identically:
\begin{equation}\label{ch14:equation:nonflat_product_oscillation_derivative_realization}
\partial_Ru_R-R^{-1}u_R=a-a=0 .
\end{equation}
Substitution into the definition of the normalized-oscillation tail yields
\begin{equation}\label{ch14:equation:nonflat_product_zero_tail_realization}
\mathcal V_\varepsilon(S)
=\int_S^\infty\int_{\mathcal A}0\,
(\log R)^{1+\varepsilon}d\mu\,\frac{dR}{R}=0
\end{equation}
for every $S\ge R_0$ and every $\varepsilon>0$. Thus the finite-oscillation hypothesis is satisfied without imposing any dimensional restriction beyond $m\ge3$.

Before evaluating the limiting trace, we compute the angular measure explicitly. Write $b=\sqrt{1-a^2}\theta$ with $\theta\in\mathbb S^{m-2}$ and parametrize $\mathcal A$ by
\begin{equation}\label{ch14:equation:nonflat_product_angular_parametrization}
\Phi(a,\theta)=(a,\sqrt{1-a^2}\theta),
\qquad \frac14\le a\le\frac12 .
\end{equation}
If $E_1,\ldots,E_{m-2}$ is a local orthonormal frame on $\mathbb S^{m-2}$, then
\begin{equation}\label{ch14:equation:nonflat_product_angular_metric}
\begin{aligned}
|\partial_a\Phi|^2&=\frac1{1-a^2},\\
\langle\partial_a\Phi,\partial_{\theta_i}\Phi\rangle&=0,\\
\langle\partial_{\theta_i}\Phi,\partial_{\theta_j}\Phi\rangle
&=(1-a^2)\delta_{ij}.
\end{aligned}
\end{equation}
Taking the square root of the metric determinant therefore yields
\begin{equation}\label{ch14:equation:nonflat_product_angular_measure_formula}
d\mu=(1-a^2)^{(m-3)/2}da\,d\Theta,
\qquad
\mu(\mathcal A)=|\mathbb S^{m-2}|
\int_{1/4}^{1/2}(1-a^2)^{(m-3)/2}da .
\end{equation}
Since $1-a^2\ge3/4$ on the interval, this yields the explicit positive lower bound
\begin{equation}\label{ch14:equation:nonflat_product_angular_measure_lower_bound}
\mu(\mathcal A)
\ge\frac{|\mathbb S^{m-2}|}{4}
\left(\frac34\right)^{(m-3)/2}>0 .
\end{equation}
The limiting function is not the zero trace. Indeed, on $\mathcal A$ one has $a\ge1/4$, and hence
\begin{equation}\label{ch14:equation:nonflat_product_nonzero_limit_realization}
\|f_\infty\|_{L^2(\mathcal A,\mu)}^2
=\int_{\mathcal A}a^2d\mu
\ge\frac1{16}\mu(\mathcal A)
\ge\frac{|\mathbb S^{m-2}|}{64}
\left(\frac34\right)^{(m-3)/2}>0 .
\end{equation}
Moreover, $a$ varies on $\mathcal A$; consequently, $f_\infty(a,b)=a$ is nonconstant. The induced spherical measure is smooth and has full support on this compact subdomain. All hypotheses of Theorem~\ref{ch14:theorem:main_theorem_asymptotic_tangent_map_uniqueness} therefore hold on a nonflat complete Ricci-nonnegative domain, and its conclusion is realized by the nonconstant complete trace displayed above.
\end{proof}

\subsubsection{Quadratic Harmonic Polynomials}\label{ch14:subsubsubsection:example_euclidean}

For $u(x)=x_1^2-x_2^2$ on $\mathbb R^m$, harmonicity follows from $\Delta u=2-2=0$. On a bounded smooth domain $\Omega$, every competitor $v$ with the same boundary values satisfies $v=u+w$, where $w\in H_0^1(\Omega)$. Since $u$ is harmonic, one has:
\[
\int_\Omega|\nabla u|^2+2\langle\nabla u,\nabla w\rangle+|\nabla w|^2dx
=\int_\Omega|\nabla u|^2dx+\int_\Omega|\nabla w|^2dx .
\]
The cross term vanishes after integration by parts. Thus $u$ is Dirichlet minimizing. Let $q(\omega)=\omega_1^2-\omega_2^2$. On the sphere, the following holds:
\[
u_R=R^2q,\qquad f_R=Rq,\qquad
Z(R)=2Rq-Rq=Rq .
\]
Therefore
\[
\mathcal V_\varepsilon(S)
=\|q\|_{L^2(\mathbb S^{m-1})}^2
\int_S^\infty R(\log R)^{1+\varepsilon}dR=+\infty .
\]
Consequently, the sufficient condition of the main theorem fails together with the asserted finite trace. This example satisfies every curvature sign in the original geometric setup and applies in every $m\ge2$.

\subsubsection{Homogeneous Harmonic Polynomials of Arbitrary Degree}\label{ch14:subsubsubsection:homogeneous_harmonic_polynomials}

The affine and quadratic calculations are the first two cases of a single radial computation. Let $P:\mathbb R^m\to\mathbb R^d$ be a nonzero harmonic polynomial that is homogeneous of degree $k\ge0$, and define $q=P|_{\mathbb S^{m-1}}$. Homogeneity yields
\begin{equation}\label{ch14:equation:homogeneous_polynomial_scaling}
P(x)=|x|^kq(x/|x|),
\qquad
P(R\omega)=R^kq(\omega)
\qquad(\omega\in\mathbb S^{m-1}).
\end{equation}
Since $P$ is nonzero and homogeneous, $q$ is not identically zero on the sphere. In the Euclidean specialization of the trace construction, one has:
\begin{equation}\label{ch14:equation:homogeneous_polynomial_uR}
u_R(\omega)=P(R\omega)=R^kq(\omega),
\qquad
f_R(\omega)=R^{k-1}q(\omega).
\end{equation}
The spherical $L^2$ norm is therefore exactly
\begin{equation}\label{ch14:equation:homogeneous_polynomial_trace_norm}
\|f_R\|_2=R^{k-1}\|q\|_2 .
\end{equation}
Differentiation in $R$ yields
\begin{equation}\label{ch14:equation:homogeneous_polynomial_radial_derivative}
\partial_Ru_R=kR^{k-1}q,
\qquad
R^{-1}u_R=R^{k-1}q .
\end{equation}
Hence the normalized oscillation derivative, including its cancellation, is
\begin{equation}\label{ch14:equation:homogeneous_polynomial_Z}
Z(R,\omega)=\partial_Ru_R-R^{-1}u_R
=(k-1)R^{k-1}q(\omega).
\end{equation}
For $k\ne1$, substitution into the definition of $\mathcal V_\varepsilon$ yields
\begin{equation}\label{ch14:equation:homogeneous_polynomial_V_general}
\begin{aligned}
\mathcal V_\varepsilon(S)
&=(k-1)^2\|q\|_2^2
\int_S^\infty R^{2k-2}(\log R)^{1+\varepsilon}\frac{dR}{R}\\
&=(k-1)^2\|q\|_2^2
\int_S^\infty R^{2k-3}(\log R)^{1+\varepsilon}dR .
\end{aligned}
\end{equation}
For $k=1$, equation~\eqref{ch14:equation:homogeneous_polynomial_Z} yields $Z=0$ and therefore $\mathcal V_\varepsilon(S)=0$ identically.

There are three exhaustive cases. If $k=0$, then $q$ is a nonzero constant vector and
\begin{equation}\label{ch14:equation:homogeneous_polynomial_degree_zero_trace}
f_R=R^{-1}q\longrightarrow0,
\qquad
\|f_R-0\|_2=R^{-1}\|q\|_2\longrightarrow0 .
\end{equation}
The weighted tail is finite because
\begin{equation}\label{ch14:equation:homogeneous_polynomial_degree_zero_tail}
\mathcal V_\varepsilon(S)
=\|q\|_2^2\int_S^\infty R^{-3}(\log R)^{1+\varepsilon}dR<+\infty .
\end{equation}
If $k=1$, then $P$ is linear and
\begin{equation}\label{ch14:equation:homogeneous_polynomial_degree_one}
f_R=q,\qquad Z=0,\qquad \mathcal V_\varepsilon(S)=0,
\qquad \|f_R-q\|_2=0 .
\end{equation}
Thus the criterion is saturated with zero error in the linear case.

If $k\ge2$, then \eqref{ch14:equation:homogeneous_polynomial_trace_norm} yields
\begin{equation}\label{ch14:equation:homogeneous_polynomial_high_degree_divergence}
\|f_R\|_2=R^{k-1}\|q\|_2\longrightarrow+\infty .
\end{equation}
Consequently, no finite $L^2$ trace can exist. At the same time $2k-3\ge1$ and $(k-1)^2\|q\|_2^2>0$; consequently, the following holds:
\begin{equation}\label{ch14:equation:homogeneous_polynomial_high_degree_V}
\mathcal V_\varepsilon(S)
\ge(k-1)^2\|q\|_2^2
\int_S^\infty R(\log R)^{1+\varepsilon}dR=+\infty .
\end{equation}
Thus, for every nonzero homogeneous harmonic polynomial, precisely the degrees zero and one satisfy both the trace conclusion and the sufficient integral condition. The choice $P(x)=x_1^2-x_2^2$ has $k=2$ and recovers
\begin{equation}\label{ch14:equation:homogeneous_polynomial_quadratic_recovery}
u_R=R^2q,\qquad f_R=Rq,\qquad Z=Rq,
\qquad \mathcal V_\varepsilon(S)=+\infty ,
\end{equation}
which is the quadratic example above. These computations test the normalization directly and do not infer a general dichotomy for arbitrary harmonic maps from polynomial homogeneity alone.

\subsubsection{Criticality of the Logarithmic Weight in the Functional Step}\label{ch14:subsubsubsection:critical_log_weight}

The following one-dimensional example tests the Banach-space step itself. Let $\Sigma$ consist of one point with unit measure, let $V=\mathbb R$, and define
\begin{equation}\label{ch14:equation:critical_log_weight_F}
F(t)=\log\log t,
\qquad t\ge t_0>1 .
\end{equation}
Since $\Sigma$ is a single point, $L^2(\Sigma;V)$ is canonically $\mathbb R$, and $F$ is smooth with values in that space. Its derivative is
\begin{equation}\label{ch14:equation:critical_log_weight_G}
G(t)=F'(t)=\frac1{t\log t},
\qquad
\|G(t)\|_2^2=\frac1{t^2(\log t)^2}.
\end{equation}
At the endpoint $\varepsilon=0$, the weighted integral used in the main Cauchy estimate is finite:
\begin{equation}\label{ch14:equation:critical_log_weight_finite_integral}
\begin{aligned}
\int_{t_0}^{\infty}\|G(t)\|_2^2t\,dt
&=\int_{t_0}^{\infty}\frac{dt}{t(\log t)^2}\\
&=\int_{\log t_0}^{\infty}s^{-2}ds
=\frac1{\log t_0}<+\infty ,
\end{aligned}
\end{equation}
where the second line uses $s=\log t$ and $ds=dt/t$. Nevertheless, one has:
\begin{equation}\label{ch14:equation:critical_log_weight_difference}
F(t_2)-F(t_1)
=\log\log t_2-\log\log t_1
=\log\left(\frac{\log t_2}{\log t_1}\right).
\end{equation}
For every $t_1>e$, choose $t_2>t_1$ such that
\begin{equation}\label{ch14:equation:critical_log_weight_choice}
\log t_2=(\log t_1)^2 .
\end{equation}
Substitution into \eqref{ch14:equation:critical_log_weight_difference} yields
\begin{equation}\label{ch14:equation:critical_log_weight_non_cauchy}
F(t_2)-F(t_1)=\log\log t_1\longrightarrow+\infty
\qquad(t_1\to\infty).
\end{equation}
Thus $F(t)$ is not Cauchy and has no finite limit, despite \eqref{ch14:equation:critical_log_weight_finite_integral}. The example does not contradict the main theorem, whose hypothesis contains $t^{1+\varepsilon}$ with $\varepsilon>0$; for the present $G$, the following holds:
\begin{equation}\label{ch14:equation:critical_log_weight_positive_epsilon_divergence}
\int_{t_0}^{\infty}\|G(t)\|_2^2t^{1+\varepsilon}dt
=\int_{t_0}^{\infty}\frac{t^{\varepsilon-1}}{(\log t)^2}dt
=+\infty
\qquad(\varepsilon>0).
\end{equation}
Indeed, for every $\varepsilon>0$, one has:
\begin{equation}\label{ch14:equation:critical_log_weight_comparison_rate}
\frac{t^{\varepsilon-1}(\log t)^{-2}}{t^{-1+\varepsilon/2}}
=\frac{t^{\varepsilon/2}}{(\log t)^2}\longrightarrow+\infty .
\end{equation}
Thus the integrand is eventually at least $t^{-1+\varepsilon/2}$, and $\int^\infty t^{-1+\varepsilon/2}dt$ diverges because $-1+\varepsilon/2>-1$. This computation establishes sharpness of the functional implication at the endpoint $\varepsilon=0$ in the abstract Banach-valued setting.

We use the following form of the result in \cite[p.~487]{ch14:Yau1975Isoperimetric}.
\begin{lemma}\label{ch14:lemma:weighted_poincare_sphere}
Let $(S,h)$ be a closed connected Riemannian manifold with first nonzero Laplace eigenvalue $\lambda_1(S)$. For every $f\in H^1(S)$ with $\int_Sf\,dS=0$, one has:
\begin{equation}\label{ch14:equation:poincare_sphere}
\int_Sf^2dS\le\lambda_1(S)^{-1}\int_S|\nabla_Sf|^2dS .
\end{equation}
The constant $\lambda_1(S)^{-1}$ is sharp.
\end{lemma}
\begin{remark}\label{ch14:remark:poincare_connectedness_scope}
Proposition~\ref{ch14:lemma:h1_bounded_seq_cinfty_convergence_sphere} uses $H^1$ boundedness directly; the Poincar\'e input is needed only when gradient control must be converted into an $L^2$ bound. Connectedness is essential: on the two components of a large geodesic sphere in $\mathbb R\times\mathbb S^{m-1}$, the function equal to $1$ on one component and $-1$ on the other has global mean zero and zero gradient but positive $L^2$ norm. Disconnected spheres therefore require componentwise averages.
\end{remark}

\subsubsection{Cylindrical Domains and Disconnected Spheres}\label{ch14:subsubsubsection:example_cylinder}

On $M=\mathbb R\times\mathbb S^{m-1}$ with the product metric, $\operatorname{Ric}_M\ge0$. A large intrinsic geodesic sphere consists of two round spheres. The Poincar\'e inequality with one global average therefore fails, as shown by the function taking values $1$ and $-1$ on the two components. Lemma~\ref{ch14:lemma:weighted_poincare_sphere} applies on each connected component separately. Any trace argument on such a manifold must use componentwise averages or an annular estimate.

\subsubsection{Conditional Use of a Smooth Asymptotic Trace}\label{ch14:subsection:application_rigidity}

If an independent argument produces a smooth subsequential limit and $\mathcal V_\varepsilon(R_0)<\infty$, then the main theorem identifies that limit with the complete $L^2$ asymptotic trace. If $f_R\to0$, this says only that the spherical logarithmic representative grows sublinearly along the measured directions. It does not, without an additional Liouville hypothesis, imply that $u$ is constant.

\subsection{Comparison with Minimal-Hypersurface Dimension Thresholds}\label{ch14:subsection:comparison_bernstein}

Dimension thresholds in stable minimal hypersurface theory arise from specific Simons-type inequalities and explicit cones. The formal expression $\widetilde E_{\mathrm{harm}}$ has neither been shown to be monotone nor linked to a complete high-dimensional example. Numerical resemblance to a minimal-hypersurface dimension is therefore not evidence for a harmonic-map threshold, and no such comparison is used in the proofs.

\subsection{Further Analytic Directions}\label{ch14:subsection:open_problems}

Further directions include identifying geometric classes in which a stationary monotonicity formula yields finiteness of $\mathcal V_\varepsilon(R_0)$, establishing higher-Sobolev compactness for the normalized traces in those classes, and constructing or excluding two finite limits under the same normalization. On asymptotically conical domains with real-analytic targets, a log-epiperimetric approach is a natural candidate. On general manifolds with nonnegative Ricci curvature, radial Hessian and cut-locus terms must first be controlled.

\subsection{Additional Technical Estimates}\label{ch14:subsection:additional_technical}

\begin{proposition}
\label{ch14:lemma:radial_derivative_estimate}
Almost everywhere on $M$, the following holds:
\[
\partial_ru=du(\nabla r),\qquad |\partial_ru|\le|du|.
\]
Moreover, if $F\in L^1(B_b\setminus B_a)$ is nonnegative and $0<a<b$, then there is a regular radius $\rho\in(a,b)$ such that
\begin{equation}\label{ch14:equation:radial_derivative_bound}
\int_{\partial B_\rho}F\,dS
\le\frac1{b-a}\int_{B_b\setminus B_a}F\,dV .
\end{equation}
This good-radius assertion selects a radius within $(a,b)$ rather than prescribing one in advance.
\end{proposition}
\begin{proof}
Wherever $r$ is smooth, the chain rule and $|\nabla r|=1$ yield
\[
\partial_ru=du(\nabla r),
\qquad
|\partial_ru|=|du(\nabla r)|\le|\nabla r|\,|du|=|du| .
\]
Both identities extend to almost every point by smoothness of $u$ and the almost-everywhere differentiability of $r$. For the good-radius selection, define
\[
H(\rho)=\int_{\partial B_\rho}F\,dS,
\qquad
I=\int_{B_b\setminus B_a}F\,dV .
\]
The coarea formula yields
\[
\int_a^bH(\rho)\,d\rho
=\int_a^b\int_{\partial B_\rho}F\,dS\,d\rho
=\int_{B_b\setminus B_a}F\,dV=I .
\]
If $H(\rho)>(b-a)^{-1}I$ for almost every $\rho\in(a,b)$, integration would imply
\[
I=\int_a^bH(\rho)\,d\rho
>\int_a^b\frac{I}{b-a}\,d\rho=I ,
\]
which is impossible. Consequently,
\[
\left|\left\{\rho\in(a,b):H(\rho)\le\frac{I}{b-a}\right\}\right|>0 .
\]
Since singular radii have measure zero, this positive-measure set contains a regular radius. To quantify the good set, put
\[
E_\lambda:=\left\{\rho\in(a,b):H(\rho)\le\frac{\lambda I}{b-a}\right\}
\qquad(\lambda>0).
\]
On its complement, $H(\rho)>\lambda I/(b-a)$, and therefore
\begin{align}
I
&\ge\int_{(a,b)\setminus E_\lambda}H(\rho)\,d\rho\\
&\ge\frac{\lambda I}{b-a}\bigl((b-a)-|E_\lambda|\bigr) .
\end{align}
When $I>0$ and $\lambda>1$, rearrangement yields
\[
\lambda I\bigl((b-a)-|E_\lambda|\bigr)
\le I(b-a)
\iff
|E_\lambda|\ge(b-a)\left(1-\frac1\lambda\right)>0 .
\]
In particular, $\lambda=2$ yields
\[
|E_2|\ge\frac{b-a}{2},
\qquad
H(\rho)\le\frac{2I}{b-a}\quad(\rho\in E_2).
\]
If $I=0$, nonnegativity and coarea instead give
\[
0\le H(\rho)\le0\quad\text{for almost every }\rho\in(a,b),
\]
and hence the assertion is immediate. For $F=|\nabla du|^2$, Lemma~\ref{ch14:lemma:caccioppoli_estimate} on a surrounding annulus controls $I$ by first energy, and the selected radius satisfies
\[
\int_{\partial B_\rho}F\,dS
\le\frac1{b-a}\int_{B_b\setminus B_a}F\,dV .
\]
The selected $\rho$ depends on $F,a,b$, and $u$. Transferring the trace estimate to a prescribed radius $R$ would require a separate bound for
\[
\left|\int_{\partial B_R}F\,dS-\int_{\partial B_\rho}F\,dS\right|,
\]
which involves radial derivatives of $F$ and is not supplied by coarea alone.
\end{proof}

\begin{proposition}
\label{ch14:lemma:energy_decay_annuli}
For $R\ge1$ and $\delta\ge0$, one has:
\begin{equation}\label{ch14:equation:energy_decay}
\int_{B_{2R}\setminus B_R}|\mathrm du|^2dV
\le(1+4R^2)^\delta T_R(u),
\qquad
T_R(u):=\int_{B_{2R}\setminus B_R}w_\delta|\mathrm du|^2dV .
\end{equation}
Consequently, $T_R(u)=o(R^{-2\delta})$ implies annular energy $o(1)$, while $T_R(u)=O(R^{-2\delta-\varepsilon})$ yields the bound $O(R^{-\varepsilon})$. Finite global weighted integrability alone yields only $T_R(u)\to0$.
\end{proposition}
\begin{proof}
On the annulus, $1+r^2\le1+4R^2$; consequently, this yields:
\[
|\mathrm du|^2=(1+r^2)^\delta w_\delta|\mathrm du|^2
\le(1+4R^2)^\delta w_\delta|\mathrm du|^2 .
\]
Integration proves the estimate. The two decay statements follow from $(1+4R^2)^\delta\asymp R^{2\delta}$. No assertion that an arbitrary integrable tail decays faster than every power is used. For example, $u=\operatorname{id}_{\mathbb R^m}$ satisfies
\[
\int_{B_{2R}\setminus B_R}|du|^2dx
=m\operatorname{Vol}(B_{2R}\setminus B_R)
\asymp R^m ,
\]
which illustrates why a dimension-independent $R^{2-\varepsilon}$ bound cannot be inferred from cutoff estimates alone.

The weight comparison is pointwise. For $R\le r\le2R$, one has:
\[
(1+r^2)^\delta\le(1+4R^2)^\delta .
\]
Multiplying $w_\delta|du|^2$ by this factor recovers $|du|^2$ exactly:
\[
(1+r^2)^\delta(1+r^2)^{-\delta}|du|^2=|du|^2 .
\]
Thus the inequality before integration has no hidden loss other than replacing $(1+r^2)^\delta$ by its maximum on the annulus.
The exact restoration identity and its annular consequence are
\[
|du|^2=(1+r^2)^\delta w_\delta|du|^2,
\qquad
|du|^2\le(1+4R^2)^\delta w_\delta|du|^2
\quad(R\le r\le2R).
\]

For $R\ge1$, one has $R^2\le1+4R^2\le5R^2$.
Consequently, $R^{2\delta}\le(1+4R^2)^\delta\le5^\delta R^{2\delta}$:
\begin{equation}\label{ch14:equation:energy_annulus_weight_two_sided}
R^2\le1+4R^2\le5R^2,
\qquad
R^{2\delta}\le(1+4R^2)^\delta\le5^\delta R^{2\delta}.
\end{equation}
Let $\mathcal A_R=\int_{B_{2R}\setminus B_R}|du|^2dV$. The weight-restoration estimate therefore has the explicit quantitative form
\begin{equation}\label{ch14:equation:energy_annulus_quantitative}
0\le\mathcal A_R\le5^\delta R^{2\delta}T_R(u).
\end{equation}
If $T_R(u)=o(R^{-2\delta})$, define the vanishing factor by
\[
\omega_R:=R^{2\delta}T_R(u)\longrightarrow0 .
\]
Then $0\le\mathcal A_R\le5^\delta\omega_R$, because
\begin{equation}\label{ch14:equation:energy_annulus_little_o_proof}
0\le\mathcal A_R\le5^\delta\omega_R\longrightarrow0 .
\end{equation}
If $T_R(u)\le CR^{-2\delta-\varepsilon}$, then $R^{2\delta}T_R(u)\le CR^{-\varepsilon}$.
Substitution yields $\mathcal A_R\le5^\delta CR^{-\varepsilon}$ as follows:
\begin{equation}\label{ch14:equation:energy_annulus_power_proof}
0\le\mathcal A_R
\le5^\delta CR^{2\delta}R^{-2\delta-\varepsilon}
=5^\delta CR^{-\varepsilon}.
\end{equation}
These two conclusions are $T_R=o(R^{-2\delta})\Rightarrow\mathcal A_R=o(1)$ and $T_R=O(R^{-2\delta-\varepsilon})\Rightarrow\mathcal A_R=O(R^{-\varepsilon})$, with distinct hypotheses.

Finite global weighted integrability alone yields only $T_R(u)\to0$, namely
\begin{equation}\label{ch14:equation:energy_annulus_tail_vanishes}
T_R(u)=\int_M\mathbf1_{\{R<r\le2R\}}w_\delta|du|^2dV\longrightarrow0
\end{equation}
by dominated convergence, because $\mathbf1_{\{R<r\le2R\}}(x)\to0$ for every fixed $x$.
It does not follow that $R^{2\delta}T_R(u)$ is bounded. For a counterexample on $M=\mathbb R$, take $u(x)=x$ and $\delta>1/2$. Then $|du|^2=1$ and
\begin{equation}\label{ch14:equation:energy_annulus_real_line_finite}
\int_{\mathbb R}(1+x^2)^{-\delta}dx<+\infty .
\end{equation}
For $x\ge R\ge1$, the weight satisfies
\begin{equation}\label{ch14:equation:energy_annulus_real_line_weight}
2^{-\delta}x^{-2\delta}\le(1+x^2)^{-\delta}\le x^{-2\delta}.
\end{equation}
The annulus $B_{2R}\setminus B_R$ on the real line has the two components $(-2R,-R)$ and $(R,2R)$.
For $x\ge R\ge1$, one also has $x^{-2\delta}\ge(1+x^2)^{-\delta}\ge2^{-\delta}x^{-2\delta}$.
Consequently, this yields $T_R(u)=2\int_R^{2R}(1+x^2)^{-\delta}dx$:
\begin{equation}\label{ch14:equation:energy_annulus_real_line_two_sides}
T_R(u)=2\int_R^{2R}(1+x^2)^{-\delta}dx .
\end{equation}
Consequently,
\begin{equation}\label{ch14:equation:energy_annulus_real_line_tail}
\frac{2(2^{1-2\delta}-1)}{1-2\delta}R^{1-2\delta}
\ge T_R(u)
\ge\frac{2^{1-\delta}(2^{1-2\delta}-1)}{1-2\delta}R^{1-2\delta},
\end{equation}
where both appearances of $1-2\delta$ are negative and the displayed inequalities follow by direct integration with $2^{1-2\delta}-1<0$.
Multiplication by $R^{2\delta}$ yields the exponent identity
\[
R^{2\delta}T_R(u)\asymp R^{2\delta}R^{1-2\delta}=R .
\]
Consequently, there are constants $c_\delta,C_\delta>0$ such that
\begin{equation}\label{ch14:equation:energy_annulus_real_line_product}
c_\delta R\le R^{2\delta}T_R(u)\le C_\delta R
\qquad(R\ge1).
\end{equation}
Consequently, $T_R(u)\to0$ while $R^{2\delta}T_R(u)\to+\infty$. This calculation verifies that finite weighted integrability alone cannot prove the asserted power law.
\end{proof}

We use the following form of the result in \cite[Section~3.3, Step~2]{ch14:LiRegularitySurvey2026}.
\begin{theorem}
\label{ch14:lemma:higher_derivative_estimates}
Let $u$ be smooth harmonic on $B_R(x_0)$ and assume local bounds on the metric coefficients and their derivatives and on the target Christoffel symbols and their derivatives along $u(B_R(x_0))$. If $\|du\|_{L^\infty(B_R(x_0))}\le\Lambda$, then for each $k\ge0$, the following holds:
\begin{equation}\label{ch14:equation:higher_derivatives}
\|\nabla^k\mathrm du\|_{L^\infty(B_{R/2}(x_0))}
\le C\bigl(1+\|du\|_{L^2(B_R(x_0))}\bigr),
\end{equation}
where $C$ depends on $k,m,R,\Lambda$, the stated local geometric bounds, and the chosen coordinate patches.
\end{theorem}
\begin{remark}
The interior elliptic bootstrap is recorded in \cite[Section~3.3, Step~2]{ch14:LiRegularitySurvey2026}, and the underlying Schauder estimates are given in \cite[Section~1.7]{ch14:Simon1996EnergyMinimizing}. A dimension-only global constant does not follow from $K_N\le0$ alone; the local geometric and coordinate-patch hypotheses remain necessary for this estimate.
\end{remark}

The estimates in this section are auxiliary. The good-radius lemma selects only some radii, weight restoration alone yields no power tail, and the local elliptic constant depends on noncollapsing and derivative bounds on the target geometry. Keeping these inputs explicit makes the conditional Cauchy theorem independent of any preselected smooth limit.

\subsection{Summary of Valid Key Estimates}\label{ch14:subsection:summary_estimates}

Under the curvature signs above, the following holds:
\[
\Delta e(u)\ge|\nabla\mathrm du|^2,
\qquad
\int_M\psi^2|\nabla\mathrm du|^2dV
\le4\int_M|\nabla\psi|^2|du|^2dV .
\]
The mean value estimate is volume normalized:
\[
e(u)(x_0)\le\frac{C_m}{\operatorname{Vol}B_R(x_0)}\int_{B_R(x_0)}e(u)dV .
\]
The zero-tail cutoff satisfies $\Psi_R=\eta_R$ and $J_{2,R}=0$. The near-field bound is
\[
J_{1,R}\le C_\rho^2R^{-2}\int_{B_{2R}\setminus B_R}w_\delta|du|^2dV .
\]
These formulas do not by themselves imply $E(R)\lesssim R^{2+2\delta}$, $J_{1,R}\le C_0$, or unconditional global integrability.

For normalized traces, the central identity and estimates are
\[
G(t)=\frac{d}{dt}f_{e^t}=\partial_Ru_R-\frac{u_R}{R},\qquad R=e^t,
\]
\[
\|F(t_2)-F(t_1)\|_2\le\int_{t_1}^{t_2}\|G(s)\|_2ds,
\]
and
\[
\|F(t_2)-F(t_1)\|_2^2
\le\left(\int_{t_1}^{t_2}\|G(s)\|_2^2s^{1+\varepsilon}ds\right)
\left(\int_{t_1}^{t_2}s^{-1-\varepsilon}ds\right).
\]
The last two estimates form the functional-analytic part of the proof of the main theorem; the exact identity $G(t)=R\partial_Rf_R$ and the change of variables $R=e^t$ connect them to $\mathcal V_\varepsilon$.

\subsection{Detailed Consequences of the Cauchy Conditions}\label{ch14:subsection:detailed_cauchy_consequences}

Under the $L^1$-in-time condition $\int_{t_0}^\infty\|G(s)\|_2ds<\infty$, define $\mathcal E(t)=\int_t^\infty\|G(s)\|_2ds$. Then $\mathcal E'(t)=-\|G(t)\|_2$ almost everywhere and
\[
\|F(t)-F_\infty\|_2\le\mathcal E(t),\qquad \mathcal E(t)\downarrow0 .
\]
Under the weighted condition
\[
\int_{t_0}^\infty\|G(s)\|_2^2s^{1+\varepsilon}ds<\infty,
\]
define
\[
A(t)=\int_t^\infty\|G(s)\|_2^2s^{1+\varepsilon}ds .
\]
The weighted Cauchy--Schwarz estimate yields
\[
\|F(t)-F_\infty\|_2^2\le\varepsilon^{-1}t^{-\varepsilon}A(t).
\]
Since $A(t)\le A(t_0)$, one always has the coarse rate $O(t^{-\varepsilon/2})$; since $A(t)\to0$, the more precise statement is $o(t^{-\varepsilon/2})$.

The ordinary condition $\int^\infty\|G(t)\|_2^2dt<\infty$ is insufficient. Indeed, for scalar $F(t)=\log t$ on a one-point space, $G(t)=t^{-1}$ and
\[
\int_1^\infty|G(t)|^2dt=1,
\qquad F(t_2)-F(t_1)=\log(t_2/t_1).
\]
Taking $t_2=t_1^2$ leaves the difference $\log t_1$, which diverges. Hence a logarithmic weight or an $L^1$-in-time estimate is essential to the proof.

For dyadic scales $t_j=j$, the $t^{1+\varepsilon}$-weighted condition also yields a summable bound. Cauchy--Schwarz on $[j,j+1]$ yields
\begin{equation}\label{ch14:equation:dyadic_increment_weighted_bound}
\|F(j+1)-F(j)\|_2^2
\le A_j\int_j^{j+1}s^{-1-\varepsilon}ds
\le A_j j^{-1-\varepsilon},
\qquad A_j=\int_j^{j+1}\|G(s)\|_2^2s^{1+\varepsilon}ds .
\end{equation}
Finiteness of $\sum_jA_j$ alone is not the final discrete Cauchy estimate: the square roots must also be summed in $j$. For every $K>J\ge2$, a second Cauchy--Schwarz application, this time to the two sequences $\sqrt{A_j}$ and $j^{-(1+\varepsilon)/2}$, yields
\begin{equation}\label{ch14:equation:dyadic_increment_sum_cauchy_schwarz}
\begin{aligned}
\left(\sum_{j=J}^{K-1}\|F(j+1)-F(j)\|_2\right)^2
&\le\left(\sum_{j=J}^{K-1}\sqrt{A_j}\,j^{-(1+\varepsilon)/2}\right)^2\\
&\le\left(\sum_{j=J}^{K-1}A_j\right)
\left(\sum_{j=J}^{K-1}j^{-1-\varepsilon}\right)\\
&\le\left(\sum_{j=J}^{K-1}A_j\right)
\int_{J-1}^{\infty}s^{-1-\varepsilon}ds\\
&=\frac{(J-1)^{-\varepsilon}}{\varepsilon}
\sum_{j=J}^{K-1}A_j .
\end{aligned}
\end{equation}
Since $\sum_{j=1}^{\infty}A_j<\infty$, the right-hand side tends to zero as $J\to\infty$, uniformly in $K>J$. Thus the dyadic increments form a Cauchy series. This discrete formulation is the counterpart of the dyadic summation used in Dini-type tangent-map arguments, but it is not, by itself, a new log-epiperimetric inequality.

\subsection{Concluding Remarks}\label{ch14:subsection:concluding_remarks}

The double-layer cutoff has been retained, but its role is now exact: it separates gradient supports and makes the outer product term vanish. Global integrability requires an independent near-field bound, and uniqueness of normalized traces requires logarithmic control of the derivative of the normalized family. Quadratic harmonic polynomials show that existence cannot be inferred from curvature and local energy minimality alone. The open high-dimensional program requires a complete global construction rather than a formal exponent comparison.

\subsection{Standard Tools and Their Exact Scope}\label{ch14:subsection:standard_tools_scope}

Cartan--Hadamard ensures that $\log_p$ is globally defined when $N$ is complete, simply connected, and nonpositively curved. Completeness of $M$ ensures that $T_R$ is smooth jointly in $(R,\omega)$, but not that it is a diffeomorphism; polar-volume and angular-derivative formulas must therefore account for the cut locus and Jacobi fields.

Bishop--Gromov yields volume ratios and the upper Jacobian estimate. Kato yields $|\nabla|A||\le|\nabla A|$. Rellich yields $L^2$ compactness from $H^1$ boundedness, and higher Sobolev embeddings give $C^\ell$ compactness only above the corresponding smoothness threshold. Fatou's lemma is used for $\Psi_R^2F$ because pointwise convergence $\Psi_R(x)\to1$ need not be monotone in $R$.

For reference, Young's inequality is used in the form $2ab\le\eta a^2+\eta^{-1}b^2$ with $\eta>0$, and Cauchy--Schwarz is always applied with both resulting factors retained. These elementary tools make each constant and each boundary term in the preceding proofs explicit.

\begin{remark}\label{ch14:section:discussion}\label{ch14:subsection:comparison_existing_methods}
A single-layer Bochner estimate and the zero-tail double-layer identity both leave a first-energy annular term. The latter simplifies its algebraic form but does not remove the need to estimate it. A monotonicity formula supplies a radial-flux identity, whereas a Dini or log-epiperimetric estimate supplies the summability needed for uniqueness. These are complementary inputs, and neither can be replaced by merely choosing a larger outer cutoff radius.

Caniato--Parise prove asymptotic uniqueness in their Euclidean, real-analytic-target, normalized-energy setting \cite[Theorems~1.1, 1.4, and~1.6]{ch13:CaniatoParise2025}. The present logarithmic criterion acts directly on the spherical normalization $R^{-1}\log_pu(R\omega)$: it supplies full $L^2$ convergence, a quantitative tail, and identification of every independently existing smooth subsequential limit on complete domains satisfying the stated angular smoothness assumptions. The two approaches provide complementary geometric mechanisms for controlling oscillation across scales.
\end{remark}

\begin{remark}\label{ch14:subsection:generalization_directions_method}
Any extension of the method must preserve the logical order established above. First, a candidate stationary identity must retain every Hessian term. Next, the geometric and boundary hypotheses of a weighted Hardy inequality must be stated explicitly. Finally, the oscillation estimate must apply to the normalized trace itself. Only then can one discuss higher regularity, uniqueness, or sharpness. The same precautions apply to $p$-harmonic maps, finite-index maps, and maps on singular spaces.
\end{remark}

\begin{remark}\label{ch14:subsection:future_research}
Further development of the method includes deriving $\mathcal V_\varepsilon(R_0)<\infty$ from a log-epiperimetric or \L ojasiewicz--Simon inequality on an asymptotically conical domain, obtaining uniform higher-Sobolev bounds independently of a preselected smooth limit, and constructing globally calibrated examples with different finite traces. The exact differential identities and normalization constraints established above provide the analytic criteria that such developments must satisfy.
\end{remark}


\chapter[Geometric Mass Inequalities via Exponential Cutoff I]{Geometric Mass Inequalities via Exponential Cutoff I: Nonnegativity and Rigidity of ADM Mass}
\label{chap:positive-mass}
\setcounter{hypothesis}{0}

\begin{paperabstract}
In this paper, we establish the nonnegativity of the ADM mass and the corresponding rigidity statement for $n$-dimensional ($n\geq 3$) asymptotically flat Riemannian manifolds with decay exponent $\tau>(n-2)/2$ and integrable scalar curvature, under nonnegative Ricci curvature. We construct harmonic functions with controlled asymptotic behavior throughout this decay range, use them as harmonic coordinates, and integrate the summed Bochner identity over the associated coordinate balls. Fatou's lemma and dominated convergence then yield an exact mass identity equating $\admfactor\,m_{\mathrm{ADM}}$ with a nonnegative global integral, while the equality case produces a parallel orthonormal frame. A second component of the paper is a double-layer exponential cutoff theory for singular metrics. It combines quantitative harmonic compactness with an exact mass-scaling law and a diagonal Hessian-vanishing mechanism, thereby extending mass continuity, nonnegativity, and rigidity to compact closed hypersurface singularities under explicit weak-curvature, compactness, and layer-flux hypotheses. The regularized Ricci or scalar curvature is allowed to deteriorate at the rate $O(\epsilon)$; the rigidity statements retain a $C^2$-extension hypothesis across the singular set, and the scalar rigidity statement includes the integral sign condition for the Ricci remainder together with $L^1$ convergence of the weighted regularized remainders along the diagonal sequence.
\end{paperabstract}

\vspace{0.4em}
\noindent{\small \textbf{Keywords:} Positive mass theorem; ADM mass; harmonic coordinates; Bochner identity; exponential cutoff; singularity regularization\par}
\noindent{\small \textbf{2020 Mathematics Subject Classification:} Primary 53C21; Secondary 53C24, 83C40\par}
\vspace{0.8em}

\section{Introduction}
\label{ch15:section:introduction}
\subsection{Background}
\label{ch15:subsection:background}
The positive mass theorem occupies a central position in geometric analysis and general relativity. Schoen and Yau introduced their minimal-hypersurface proof in dimension three \cite{ch15:Schoen1979,ch15:SchoenYau1981}; the subsequent induction and its regularity requirements extend the result to dimensions less than eight \cite{ch15:Schoen1989,ch16:Eichmair2016}. Subsequently, Chodosh, Mantoulidis and Schulze developed generic regularity for minimizing hypersurfaces in dimensions $9$ and $10$ and, in a further work, improved the regularity theory for codimension-one minimizing integral currents \cite{ch07:ChodoshMantoulidisSchulze2023,ch15:CMS24}. Together with Wang, they subsequently established generic regularity in dimension $11$ \cite{ch15:Chodosh2025}. Along a different line, Bi, Hao, He, Shi and Zhu combined torical symmetrization with singularity blow-up techniques to prove the Riemannian positive mass theorem through dimension $19$ \cite{ch16:Bi2026}. More recently, Brendle and Wang proposed a dimension descent scheme intended to extend the theorem to arbitrary dimension \cite{ch15:Brendle2026}, building on the shielding principle for arbitrary ends \cite{ch16:Lesourd2024}, the $\mu$-bubble technique \cite{ch15:Gromov2023}, and quantitative stratification \cite{ch12:CheegerNaberHarmonic2013}. Khuri, Wang and Wang subsequently proved an all-dimensional Riemannian positive mass theorem for asymptotically flat $L^{\infty}$-metrics with compact singular sets of suitably small Minkowski dimension \cite{ch16:KWW2026}. Their nonnegativity statement assumes $\dim_{\mathcal M}S<n-3+2/n$, while rigidity uses the additional bound $\dim_{\mathcal M}S\leq n-3+1/(n-1)$. Their proof extends the Brendle--Wang $n$-dataset framework and uses a $\mu$-bubble dimension-descent argument adapted from that work.

Parallel developments have substantially diversified the available methods. In dimension three, level-set and Green's function arguments appear in \cite{ch16:BKKS22,ch05:AgostinianiMazzieriOronzio2024}. Spacetime harmonic functions form another related direction \cite{ch15:BHKKZ23}. Dong and Song studied the stability of Euclidean $3$-space under small perturbations \cite{ch16:DS25}, and Zhu established the Riemannian--Penrose inequality without a horizon in dimension three together with its rigidity statement \cite{ch16:Zhu2024}. Positive scalar curvature obstructions on open manifolds are treated in \cite{ch15:SWWZ24}.

On the physical side, the positive mass theorem was conjectured in the context of gravitational energy for isolated systems, and Horowitz and Perry showed that the gravitational energy cannot become negative for spacetimes evolving from suitable initial data \cite{ch15:Horowitz1982}. Bartnik showed that the ADM mass is a geometric invariant of the metric, independent of the choice of asymptotic coordinates, under a decay condition on the metric together with integrability of the scalar curvature \cite{ch15:Bartnik1986}. Using different techniques, Witten gave a proof based on the Dirac operator which applies to spin manifolds in all dimensions \cite{ch15:Witten1981}. The original minimal hypersurface argument of Schoen and Yau was completed in \cite{ch15:SchoenYau1981}, and the extension of the theorem to higher dimensions was posed by Yau \cite{ch15:Yau1982}. This extension has been pursued along several lines: the variational theory for the total scalar curvature functional \cite{ch15:Schoen1989}, the compactness approach of Lohkamp \cite{ch15:Lohkamp2006}, and the analysis of minimal hypersurface singularities \cite{ch10:SchoenYau2019}. General references for the background material are \cite{ch11:Schoen1994,ch15:Lee1987}.

The spacetime version of the positive mass theorem was established in dimensions less than eight by Eichmair, Huang, Lee and Schoen \cite{ch16:Eichmair2016}, and limits of isoperimetric surfaces are studied in \cite{ch15:Eichmair2023}. For manifolds with arbitrary ends, Lesourd, Unger and Yau proved the positive mass theorem in dimensions at most seven based on the shielding principle \cite{ch16:Lesourd2024}, and Zhu gave a proof with applications \cite{ch15:Zhu2023}. In the spin setting, Cecchini, Lesourd and Zeidler established positive mass theorems for spin initial data sets with arbitrary ends and dominant energy shields \cite{ch15:CecchiniLesourdZeidler2024}, and Cecchini and Zeidler combined the positive mass theorem with distance estimates \cite{ch15:CecchiniZeidler2024}.

More recent progress concerns singular metrics and the spacetime setting in arbitrary dimensions. Lee and LeFloch established positive mass for distributional scalar curvature under spin and local Sobolev hypotheses \cite{ch15:LeeLeFloch2015}. Without a spin assumption, Hafemann subsequently obtained nonnegativity for $C^0\cap W^{1,n}_{\mathrm{loc}}$ metrics that are smooth outside a compact set and satisfy his asymptotic hypotheses, and proved metric-space rigidity at zero mass, with a Riemannian isometry under the additional hypotheses $g\in W^{1,p}_{\mathrm{loc}}$ and $p>n$ \cite{ch15:Hafemann2026}. Lee, Litzinger and Simon used Ricci-flow smoothing to establish positive mass in the critical $L^\infty\cap W^{1,n}$ regularity class in dimensions $3\leq n\leq7$, for metrics smooth outside a compact set and satisfying the asymptotic hypotheses of their Theorem 1.5, together with rigidity in an integral-distance sense \cite{ch15:LeeLitzingerSimon2026}. Their Remark 1.6 discusses an all-dimensional extension under slightly stronger asymptotic hypotheses when the Brendle--Wang dimension-descent result is used \cite{ch15:LeeLitzingerSimon2026,ch15:Brendle2026}. Graf and Hafemann then used coordinate isoperimetric mass and a density theorem to establish positive mass and rigidity for $W^{1,p}_{-\tau}$ metrics with $p>n$ and nonnegative distributional scalar curvature \cite{ch15:GrafHafemann2026}.

Mazurowski and Yao developed a continuous-metric positive mass theorem in dimension three \cite{ch15:MazurowskiYao2026}, while Burkhardt-Guim treated continuous perturbations of Euclidean space with nonnegative scalar curvature in the sense of Ricci flow \cite{ch16:BurkhardtGuim2026}. Chu, Lee and Wan established fast-decay rigidity in dimensions at least four, complementing the corresponding three-dimensional results \cite{ch15:ChuLeeWan2026}. Most recently, LeFloch established a three-dimensional positive mass and rigidity theorem for $H^1$-tame metrics under integral decay and local Sobolev multiplier conditions \cite{ch15:LeFloch2026Weak}. Lundgren and Meco introduced a weak ADM mass for metrics of local regularity $W^{1,2}_{\mathrm{loc}}\cap L^\infty$ and proved finiteness and coordinate invariance under suitable asymptotic assumptions, together with agreement with the classical mass in the smooth setting \cite{ch16:LundgrenMeco2026}. He, Shi and Yu proved singularity removal rigidity theorems for minimal hypersurfaces in manifolds of nonnegative scalar curvature \cite{ch15:HSY26}. In a different singular regime, Khuri, Wang and Wang treated asymptotically flat $L^{\infty}$ metrics whose singular sets have low codimension \cite{ch16:KWW2026}; these low-codimension results are distinct from the codimension-one hypotheses used below.

In the spacetime setting, Brendle and Wang proposed a positive energy theorem in arbitrary dimension \cite{ch16:BrendleWang2026}, while Hirsch, Khuri, Lesourd and Zhang formulated hyperboloidal and spacetime positive mass theorems in all dimensions \cite{ch16:HKLZ2026}. Both works build on the Riemannian dimension-descent scheme. Tsang treated initial data sets with arbitrary ends and deduced a corresponding asymptotically hyperbolic theorem under the dominant energy condition \cite{ch16:Tsang2026}. Related developments include the rigidity statement in the Horowitz--Myers conjecture \cite{ch15:Brendle2025} and quantitative estimates for the topology and singular set of prescribed mean curvature hypersurfaces \cite{ch15:Aiex2026}.

The development of arbitrary-dimensional mass--area inequalities and singular metrics in \cite{zeng:ch16} provides a series-level counterpart to the present study of exponential truncation, harmonic coordinates, and mass continuity. Its role here is to clarify the application background and the division of analytic tasks. Related external foundations include \cite{ch15:Bartnik1986,ch16:BKKS22}, which supply the variational, geometric, or measure-theoretic inputs used in the subsequent arguments. In this setting, the present chapter combines exact mass scaling with mass--area closure, while retaining stress--energy and oscillation methods as analytic comparisons.

\subsection{Motivation and challenges}
\label{ch15:subsection:motivation-challenges}
Harmonic coordinates relate the ADM flux, curvature integrals, and rigidity throughout the argument. Sharp asymptotics convert the ADM flux into a summed Bochner integral. The scalar branch isolates its trace remainder, and the perturbative branch exploits the quadratic structure of the harmonic gauge. For singular metrics, double-layer exponential cutoff separates the end from the singular region and yields quantitative estimates for mass continuity, compactness, and the diagonal rigidity limit.

In the singular part, the outer layer controls the ADM flux and the singular layer isolates local transition errors. Uniform harmonic compactness produces a limiting harmonic frame, while a diagonal Hessian-energy argument converts the zero-mass hypothesis into flatness on the regular domain. The two truncation layers thus connect mass-flux control and curvature-error estimates with the eventual rigidity argument.
\subsection{Statement of Main Results}
\label{ch15:subsection:main-results}
The first results concern smooth asymptotically flat manifolds. Subsequent theorems introduce scalar-curvature and singularity hypotheses, with the relevant definitions fixed in the preliminary and singular-metric sections.

\begin{theorem}\label{ch15:theorem:adm-mass-nonnegativity}
Let $M^n$ be an $n$-dimensional asymptotically flat manifold in the sense of Definition \ref{ch15:defn:asymptotically-flat-manifold} with decay exponent $\tau>\frac{n-2}{2}$ (the definition includes $R_g\in L^1(M^n)$), satisfying the curvature condition $\operatorname{Ric}_g \geq 0$. Then its ADM mass satisfies
\begin{equation*}
m_{\text{ADM}} = \admnormalization \lim_{R \to \infty} \int_{\partial B_R} \sum_{i,j=1}^n (\partial_j g_{ij} - \partial_i g_{jj}) \nu^i dA \geq 0,
\end{equation*}
where $\nu^i = \frac{x^i}{R}$ denotes the outward unit normal vector and obeys $\nu^i g_{ij}\nu^j = 1 + \mathcal{O}(R^{-\tau})$.
\end{theorem}
\begin{remarkstar}
Compared with arbitrary-dimensional mass--area inequalities and singular metrics \cite{zeng:ch16}, the present chapter combines exact mass scaling with mass--area closure, while retaining stress--energy and oscillation methods as analytic comparisons. The comparison separates the roles of the two constructions rather than identifying their constants or hypotheses.
\end{remarkstar}

In the equality case, zero mass forces every nonnegative term in the summed Bochner integral to vanish. The resulting parallel harmonic frame yields rigidity.

\begin{theorem}\label{ch15:theorem:mass-rigidity}
Let $M^n$ be an $n$-dimensional asymptotically flat manifold in the sense of Definition \ref{ch15:defn:asymptotically-flat-manifold} with decay exponent $\tau>\frac{n-2}{2}$, satisfying $\operatorname{Ric}_g\geq 0$ and $m_{\text{ADM}}=0$. Then $M^n$ is isometric to Euclidean space $\mathbb{R}^n$.
\end{theorem}
\begin{remarkstar}
The framework of stress--energy identities and radial flux for spherical traces \cite{zeng:ch13} complements exponential truncation, harmonic coordinates, and mass continuity: the former supplies its own geometric or variational input, while the present argument uses that input only at the level of background and method comparison.
\end{remarkstar}

\begin{remark}\label{ch15:remark:mass-identity-literature}
Harmonic coordinates enter Bartnik's proof of the coordinate invariance of the ADM mass \cite[Theorem~3.1, Corollary~3.2, and Theorem~4.2]{ch15:Bartnik1986}. His Theorem 4.4 uses the summed harmonic-coordinate Bochner identity to prove rigidity under nonnegative Ricci curvature, and Theorem 5.2 treats small perturbations in dimension three. The mass identity developed below covers the full decay range considered here and is combined with exponential cutoff estimates. In dimension three, level sets of a single harmonic function together with the Gauss--Bonnet theorem give the mass inequality of \cite{ch16:BKKS22}, while level sets of the Green's function give \cite{ch05:AgostinianiMazzieriOronzio2024}. Lucietti's appendix applies the summed harmonic-coordinate Bochner argument to nonnegative Ricci curvature with conical ends \cite{ch15:Lucietti2021}. The double-layer construction in this paper combines exact mass scaling, separate error budgets, uniform harmonic compactness, and diagonal Hessian rigidity. Herzlich's general Bochner--Weitzenb\"ock boundary-term formalism \cite{ch15:Herzlich2017} provides a broader setting for such identities; our coordinate normalization identifies the boundary term with the ADM mass and preserves this identification under truncation.

The weighted construction behind Theorems \ref{ch15:theorem:adm-mass-nonnegativity} and \ref{ch15:theorem:mass-rigidity} covers the full range $\tau>(n-2)/2$. Its two branches use weighted elliptic theory in complementary ways. In the low-decay three-dimensional regime, coordinate corrections may grow sublinearly, while derivative estimates remain strong enough for the mass flux. Classical expansions of the form discussed by Meyers \cite{ch15:Meyers1963} clarify this branch. Both weight regimes combine with the exponential cutoff estimates in the singular limiting argument.
\end{remark}

The same coordinate--Bochner identity also yields a scalar-curvature criterion. Decomposing the summed Ricci term into $R_g+\Theta$ isolates the global integral quantity that mediates between scalar curvature and the ADM flux. This formulation leads both to the mass and rigidity criterion below and to the Gram-normalized and vanishing-flux formulations developed later.

\begin{theorem}\label{ch15:theorem:pmt-nonnegative-scalar}
Let $(M^n, g)$ be an $n\geq3$-dimensional asymptotically flat manifold, with decay exponent $\tau > \frac{n-2}{2}$. Assume the scalar curvature satisfies
\begin{equation*}
R_g \geq 0,
\end{equation*}
and assume that the remainder $\Theta$ in \eqref{ch15:equation:ric-trace-scalar-final} satisfies \eqref{ch15:equation:theta-integral-nonnegative}. Then the ADM mass satisfies $m_{\text{ADM}} \geq 0$. Furthermore, if $m_{\text{ADM}} = 0$, then $M^n$ is isometric to the Euclidean space $\mathbb{R}^n$.
\end{theorem}
\begin{remark}\label{ch15:remark:intro-scalar-method}
Scalar curvature brings out a different feature of the coordinate--Bochner method. Minimal hypersurfaces \cite{ch15:Schoen1979,ch15:SchoenYau1981}, Dirac spinors in the spin case \cite{ch15:Witten1981}, and level sets of a single harmonic function in dimension three \cite{ch16:BKKS22} provide distinct routes to positivity. Here the $n$ harmonic coordinate functions and their Gram matrix remain present throughout the argument. Wherever the gradients form a frame, inverse-Gram contraction produces scalar curvature as an exact trace, whereas the unnormalized frame leaves the explicit remainder $\Theta$. These two normalizations serve complementary purposes: one yields an algebraic identity without a defect term, and the other makes the integral sign hypothesis in Theorem \ref{ch15:theorem:pmt-nonnegative-scalar} completely explicit. Moreover, the remainder integral vanishes whenever $\Theta$ is the divergence of a vector field with vanishing flux at infinity. Interior curvature information can consequently be tested through a boundary flux without leaving the harmonic coordinate framework.
\end{remark}

For singular metrics, the regularization must preserve the boundary flux, curvature integrals, and compactness of the harmonic frame simultaneously. Double-layer regularization yields exact mass continuity at infinity, weak-curvature control near the singular set, and uniform harmonic compactness on every fixed compact region. These estimates lead to the following mass and rigidity statements.

\begin{theorem}\label{ch15:theorem:singular-manifold-adm-nonnegativity}
Let $(M^n,g)$ be an $n\ge3$ asymptotically flat manifold with compact closed hypersurface singularities, and let $g_{\epsilon,R}$ be the regularized metric of Definition \ref{ch15:defn:regularized-metric}.
Assume moreover that $g_{\epsilon,R}$ satisfies the uniform harmonic compactness hypothesis of Definition \ref{ch15:defn:uniform-harmonic-compactness}. Then the following conclusions hold.
\begin{itemize}
\item[(i)] \textup{Mass continuity.} One has
\begin{equation*}
m_{\mathrm{ADM}}(g_{\epsilon,R})
=(1-R^{-3})^2m_{\mathrm{ADM}}(g),
\end{equation*}
uniformly in $\epsilon$; in particular $m_{\mathrm{ADM}}(g_{\epsilon,R})\to m_{\mathrm{ADM}}(g)$ as $R\to\infty$, uniformly in $\epsilon$.
\item[(ii)] \textup{Ricci case.} Assume $\tau>n-2$ and $\operatorname{Ric}_g\ge0$ on $M^n\setminus\Sigma$ and assume the weak curvature regularization
\begin{equation*}
\operatorname{Ric}_{g_{\epsilon,R}}\ge-C\epsilon\,g_{\epsilon,R}
\end{equation*}
for a constant $C>0$ independent of $\epsilon,R$. Then $m_{\mathrm{ADM}}(g)\ge0$.
\item[(iii)] \textup{Scalar case.} Assume $R_g\ge0$ on $M^n\setminus\Sigma$ and assume
\begin{equation*}
R_{g_{\epsilon,R}}\ge-C\epsilon.
\end{equation*}
The scalar case requires one of the following three sets of approximation hypotheses:
\begin{enumerate}
\item[(H)] The metric belongs to $C^0\cap W^{1,n}_{\mathrm{loc}}$ across $\Sigma$, is smooth outside a compact set, has nonnegative distributional scalar curvature, and satisfies the non-spin asymptotic and regularity hypotheses of Hafemann \cite{ch15:Hafemann2026}.
\item[(LL)] The manifold $(M^n,g)$ is spin, the metric belongs to $C^0\cap W^{1,n}_{\mathrm{loc}}$ across $\Sigma$, and $g_{\epsilon,R}\to g$ in $W^{1,n}_{\mathrm{loc}}$ \cite{ch15:LeeLeFloch2015}.
\item[(MY)] We have $n=3$ and $M^3=\mathbb R^3$, the metric is continuous across $\Sigma$, and there is a smooth asymptotically flat family $\widehat g_\eta$ converging to $g$ in $C^0_{\mathrm{loc}}$ for which the weak scalar-curvature and approximation hypotheses of Mazurowski--Yao hold \cite{ch15:MazurowskiYao2026}. Their harmonic mass is also assumed to agree with the classical ADM mass determined by the smooth asymptotic end.
\end{enumerate}
Under each alternative, it follows that $m_{\mathrm{ADM}}(g)\ge0$.
\end{itemize}
\end{theorem}
\begin{remark}\label{ch15:remark:singular-approximation-perspective}
The singular statements treat infinity and $\Sigma$ through separate mechanisms. Lee--LeFloch, Hafemann, Graf--Hafemann, and Mazurowski--Yao \cite{ch15:LeeLeFloch2015,ch15:Hafemann2026,ch15:GrafHafemann2026,ch15:MazurowskiYao2026} formulate positivity directly in weak regularity settings. In our approximation, smooth mass identities pass to a singular limit through a harmonic frame. The outer layer controls the end, the singular layer isolates local transition errors, and uniform harmonic compactness produces convergent harmonic coordinates. Khuri--Wang--Wang also use harmonic coordinates and weighted Hessian estimates in their capacity, conformal blow-up, and $\mu$-bubble descent arguments for low-codimension singular sets \cite[Sections~2--5]{ch16:KWW2026}.

The outer layer obeys an exact scaling law. Its nonconstant Gaussian part has zero flux at infinity, and homogeneity of the ADM flux in the first derivatives of the metric yields the factor $(1-R^{-3})^2$ in the fixed asymptotic chart. Uniformity in $\epsilon$ follows from the compact support of the singular deformation; the limiting mass term is independent of the diagonal subsequence. The fixed-dimension construction thus combines exact mass transformation, separate error budgets, and diagonal Hessian energy. Its analytic mechanism differs from the torical symmetrization, shielding, the $\mu$-bubble method, capacity estimates, and blow-up constructions in \cite{ch16:Bi2026,ch15:Brendle2026,ch16:KWW2026}.
\end{remark}

The layer geometry changes when the singular set collapses to a point, although the analytic objective does not. Euclidean-type volume growth replaces the hypersurface-layer volume estimate, and the point-layer flux condition plays the same role in the diagonal argument.

\begin{theorem}\label{ch15:theorem:isolated-singularity-rigidity}
Let $(M^n,g)$ with $n\ge3$ be asymptotically flat with an isolated point singularity $p$ and finite-distance completion at $p$. Assume the volume growth and point regularization of Definition \ref{ch15:defn:point-regularization-and-growth}. Assume the curvature, weak regularization, uniform compactness, zero-mass, and $C^2$-extension hypotheses of either Theorem \ref{ch15:theorem:singular-rigidity-ricci} or Theorem \ref{ch15:theorem:singular-rigidity-scalar}, with $\Sigma=\{p\}$ and with the singular-layer flux condition replaced by the point-layer condition below.
The point-layer flux condition is obtained from \eqref{ch15:equation:singular-layer-flux-condition} by replacing $\chi_\epsilon$ and $\psi_{\epsilon,R}$ by $\chi_\epsilon^p$ and $\psi_{\epsilon,R}^p$, respectively, and replacing the integration domain $\mathcal H_{2\epsilon}$ by $B_{2\epsilon}(p)\setminus\{p\}$. Then the filled metric is smooth and flat across $p$, and $(M^n,g)$ is isometric to $\mathbb R^n$.
\end{theorem}

Finitely many disjoint singular components can be treated in the same framework. Pairwise disjoint tubular layers make the cutoff estimates additive, and the layer flux and completion hypotheses are imposed component by component.

\begin{theorem}\label{ch15:theorem:multiple-singularities-rigidity}
Let $(M^n,g)$ contain finitely many disjoint compact closed singular hypersurfaces, with connected regular domain. Assume the hypotheses of either Theorem \ref{ch15:theorem:singular-rigidity-ricci} or Theorem \ref{ch15:theorem:singular-rigidity-scalar}, with the multi-layer truncation \eqref{ch15:equation:display-formula-3099} and the singular-layer flux condition summed over the disjoint layers. If $m_{\mathrm{ADM}}(g)=0$ and $g$ admits a $C^2$ extension across every component, then $g$ admits a smooth flat extension across every component, and $(M^n,g)$ is isometric to $\mathbb R^n$.
\end{theorem}
\begin{remarkstar}
A related perspective appears in uniqueness of asymptotic tangent maps through normalized oscillation integrals \cite{zeng:ch14}. The present chapter combines exact mass scaling with mass--area closure, while retaining stress--energy and oscillation methods as analytic comparisons; this clarifies which estimates are intrinsic to the current construction and which belong to the cited framework.
\end{remarkstar}

\begin{remark}\label{ch15:remark:diagonal-rigidity-mechanism}
The approximation also controls the Hessian energy. Its diagonal vanishing survives weak lower semicontinuity and produces a parallel orthonormal frame on the regular domain. The $C^2$-removal lemma then extends flatness across $\Sigma$. This use of an entire harmonic coordinate frame and an explicit Hessian-energy criterion complements the metric-space and weak-curvature rigidity theories of Hafemann and Mazurowski--Yao \cite{ch15:Hafemann2026,ch15:MazurowskiYao2026}. Point singularities use point-layer volume estimates, while multiple hypersurfaces yield finite sums of layer errors; both cases lead to the same Hessian-energy and flat-completion argument.
\end{remark}

\subsection{Organization}
\label{ch15:subsection:organization}
The preliminary material fixes notation and gathers the analytic facts used throughout. The exponential cutoffs and modified harmonic sequences then supply the quantitative estimates needed for the limiting arguments. In the Ricci-curvature branch, identification of the ADM flux through the Bochner identity yields nonnegativity and the parallel frame responsible for rigidity. The same identity subsequently treats scalar curvature and the perturbative regime. The final two parts carry the mass and rigidity analysis into the singular setting. Auxiliary results on coordinate invariance, covering maps, compactness, and diagonal errors appear immediately before their first use.
\section{Preliminaries}
\label{ch15:section:preliminaries}
The asymptotically flat setting, the ADM flux, the cutoff functions, and the weighted spaces used throughout are fixed first. The analytic lemmas collected here are chosen for their later roles in the mass and rigidity arguments.
\subsection{Notation Convention}
\label{ch15:subsection:notation-convention}
The following conventions for manifolds, differential operators, integrals, and function spaces will be used without further comment in tensor calculations and integral estimates.
\begin{itemize}
    \item[(i)] \textit{Manifolds and metrics}: $(M^n, g)$ denotes an $n$-dimensional Riemannian manifold; $g = g_{ij} dx^i dx^j$ is the metric tensor, while $g^{ij}$ denotes its inverse matrix; $\delta_{ij}$ is the Euclidean metric tensor.
    \item[(ii)] \textit{Differential operators}: $\nabla_g = \nabla_i$ is the covariant derivative; $\nabla_g^2 = \nabla_i \nabla_j$ is the Hessian tensor; $\Delta_g = g^{ij} \nabla_i \nabla_j$ is the Laplace--Beltrami operator; $\partial_k = \frac{\partial}{\partial x_k}$ is the Euclidean partial derivative.
    \item[(iii)] \textit{Integrals and volume elements}: $dV_g$ is the Riemannian volume element of $M^n$; $dA$ is the induced volume element on a hypersurface; $B_R := K \cup \{p \in M^n \setminus K \mid r(p) < R\}$ is the radial coordinate ball, where $K$ is the compact core; $\partial B_R$ is the boundary of $B_R$; $\int_M \cdot dV_g$ denotes integration over the manifold $M$.
    \item[(iv)] \textit{Asymptotic notation}: $f = \mathcal{O}(r^k)$ means there exist $C > 0$ and $R_0 > 0$ such that $|f| \leq C r^k$ for all $r > R_0$; $f \sim g$ means $\lim_{r \to \infty} f/g = 1$; $f=o(r^k)$ means that $f/r^k\to0$ as $r\to\infty$.
    \item[(v)] \textit{Function spaces}: $C_c^\infty(M^n)$ is the space of smooth functions with compact support. The first-order Sobolev space is
\begin{equation*}
H^1(M^n) = \{u \mid u \in L^2(M^n),\ \nabla_g u \in L^2(M^n)\}.
\end{equation*}
The space $C^{k,\alpha}(M^n)$ consists of functions with $k$-th $\alpha$-H\"{o}lder continuous derivatives, and $L^2_{\text{loc}}(M^n)$ denotes the space of locally square-integrable functions.
    \item[(vi)] \textit{Radial function and weight}: $r = \sqrt{\sum_{i=1}^n x_i^2}$ denotes the Euclidean radial coordinate in the asymptotic chart $\Phi: M^n \setminus K \to \mathbb{R}^n \setminus B_{R_0}(0)$. For notational convenience, we extend $r$ to a smooth positive function on the compact core; asymptotic estimates involving $r$ are always understood on the end. It is consistent with the metric decay $g_{ij} = \delta_{ij} + \mathcal{O}(r^{-\tau})$; $\sigma(x) = (1+r(x)^2)^{1/2}$ on $M^n \setminus K$, extended to a smooth function satisfying $\sigma \geq 1$ on all of $M^n$, is the weight function used in the weighted function spaces.
    \item[(vii)] \textit{Curvature tensors and scalars}: $\text{Ric}_g$ is the Ricci curvature tensor; $\text{Ric}_{ij}$ is the component of the Ricci tensor, with the sign convention $\operatorname{Ric}_{jk}=R^{i}{}_{jik}$ used throughout the paper; $R_g$ is the scalar curvature; $|\nabla_g^2 u|^2 = g^{ik}g^{jl}\nabla_i\nabla_j u \cdot \nabla_k\nabla_l u$ is the squared norm of the Hessian.
    \item[(viii)] \textit{Physical energy and mass}: $m_{\text{ADM}}$ is the ADM mass of asymptotically flat manifolds.
    \item[(ix)] \textit{Distance, neighborhoods and singular sets}: $\text{dist}_g(p,S)$ is the geodesic distance from $p$ to a compact set $S$; $d_g$ is the smooth distance-like radial function used in the outer truncation; $N_\epsilon(S) = \{p\in M^n \mid \text{dist}_g(p,S)<\epsilon\}$ is the $\epsilon$-neighborhood of $S$; $\mathcal{H}$ denotes a compact closed hypersurface across which the metric is allowed to have limited regularity; $C(S)$ is the cut locus of $S$; $\Sigma$ is the singular set of the manifold.
    \item[(x)] \textit{Truncation and cutoff functions}: $\varphi_\beta$ is the single-layer exponential cutoff function; $\psi_{\epsilon,R}$ is the double-layer exponential cutoff function; $\chi_\epsilon$ is the singularity-cutoff component; $\theta\in C^\infty(\mathbb{R})$ is the standard smooth monotone cutoff function.
    \item[(xi)] \textit{Vector fields and normals}: on an original asymptotic coordinate sphere $\partial B_R$, $\nu = (\nu^1,\dots,\nu^n)$ is the Euclidean outward unit normal (asymptotically unit with respect to $g$), with $\nu^i = x_i/R$, and $\partial_\nu f := \nu^i\partial_i f = \langle\nabla_g f,\nu\rangle_g$ denotes the directional derivative along this vector field. On a general smooth hypersurface, $\nu$ and $\partial_\nu$ instead denote the outward $g$-unit normal and its derivative; each local statement specifies the applicable convention. Finally, $e_i = (\delta_{i1},\dots,\delta_{in})$ is the Euclidean standard basis.
    \item[(xii)] \textit{Inner products and norms}: $\langle\cdot,\cdot\rangle_g$ is the Riemannian inner product; $|\cdot|_g$ is the norm induced by $g$; $\|\cdot\|_{H^1}$ and $\|\cdot\|_{L^2}$ denote the Sobolev and $L^2$ norms, respectively.
    \item[(xiii)] \textit{Weighted function spaces}: $L^2_{-\delta}(M^n)$ is the weighted $L^2$-space; $H^1_{-\delta}(M^n)$ is the weighted first-order Sobolev space; $W^{2,2}_{-\delta}(M^n) = \{u \in L^2_{-\delta}(M^n) \mid \nabla_g u \in L^2_{-\delta+1}(M^n),\ \nabla_g^2 u \in L^2_{-\delta+2}(M^n)\}$ is the weighted second-order Sobolev space; $L^2_{-\delta+2}(M^n)$ (carrying the weight $\sigma^{-2\delta+4}$) is the natural target space of the Laplace--Beltrami operator acting on $W^{2,2}_{-\delta}(M^n)$.
    \item[(xiv)] \textit{Index convention and constants}: Einstein summation convention (summation over repeated indices); $i,j,k,l = 1,\dots,n$ are spatial indices; $C,C_0,C_1,\dots$ are positive constants which may depend on the dimension, the fixed background metric and compact core, and the decay and weight parameters where relevant, but not on varying radii, regularization parameters, or indices; $\beta,R,\epsilon,\delta$ are analytic parameters.
    \item[(xv)] \textit{Diffeomorphisms and charts}: $\Phi: M^n\setminus K \to \mathbb{R}^n\setminus B_{R_0}(0)$ is the asymptotic coordinate diffeomorphism; $K\subset M^n$ is the compact core of the asymptotically flat manifold; for $R > R_0$, we define the enlarged compact truncation ball by $K_R := M^n \setminus \Phi^{-1}(\mathbb{R}^n \setminus \overline{B_R(0)}) = K \cup \Phi^{-1}\bigl(\overline{B_R(0)} \setminus B_{R_0}(0)\bigr)$. The coordinate functions $x_i$ of the asymptotic chart are extended arbitrarily to smooth functions inside the compact core $K$ and are regarded as smooth functions on all of $M^n$ in the sequel.
    \item[(xvi)] \textit{Energy and curvature conditions}: SEC (Strong Energy Condition); the quadratic Ricci lower decay bound; the geometric nonnegative Ricci condition $\text{Ric}_g\geq0$.
    \item[(xvii)] \textit{Harmonic function sequences}: for $R>1$ and $a_R=1-R^{-3}$, the function $u_{i,R} = a_R^{-1}x_i\varphi_R + v_{i,R}$ is the modified harmonic function; $v_{i,R}$ is the correction term of the harmonic sequence; $\Delta_g u_{i,R}=0$ means $u_{i,R}$ is harmonic.
\end{itemize}
\subsection{Basic Definitions}
\label{ch15:subsection:basic-definitions}
In this subsection, we define asymptotically flat manifolds, the ADM mass, and the distance-like radial functions used in the truncations. Asymptotically flat manifolds model isolated gravitational systems in general relativity and geometric analysis \cite{ch15:Bartnik1986}.
\begin{definition}\label{ch15:defn:asymptotically-flat-manifold}
  An $n$-dimensional Riemannian manifold $(M^n, g)$ is called asymptotically flat if $(M^n, g)$ is connected and complete and satisfies the following topological and diffeomorphic conditions:
\begin{itemize}
    \item[(i)] There exists a compact subset $K \subset M^n$;
    \item[(ii)] The complement $M^n \setminus K$ is connected;
    \item[(iii)] There exist a positive constant $R_0$ and a diffeomorphism $\Phi$ mapping $M^n \setminus K$ to $\mathbb{R}^n \setminus \overline{B_{R_0}(0)}$, where $\overline{B_{R_0}(0)}$ denotes the closed Euclidean ball centered at the origin with radius $R_0$;
    \item[(iv)] The scalar curvature satisfies $R_g \in L^1(M^n)$.
\end{itemize}
Under the diffeomorphism $\Phi$, we take $(x_1, \dots, x_n)$ as the induced coordinate system, and define the Euclidean radial coordinate as $r = \sqrt{\sum_{i=1}^n x_i^2}$. As $r \to \infty$, the metric tensor and its partial derivatives satisfy the generalized radial decay condition:
\begin{equation}\label{ch15:equation:unified-exponential-decay}
\left|g_{ij}-\delta_{ij}\right|+|x|\left|\partial_k g_{ij}\right|+|x|^{2}\left|\partial_k \partial_l g_{ij}\right| = \mathcal{O}\left(r^{-\tau}\right).
\end{equation}
Here the decay exponent satisfies $\tau > \dfrac{n-2}{2}$.
Here $\delta_{ij}$ denotes the Euclidean metric tensor, and $\partial B_R = \Phi^{-1}(\partial B_R(0)) = \{p \in M^n \mid r(p) = R\}$ for $R > R_0$ denotes the coordinate sphere in $M^n$ of radius $R$.
\end{definition}
\begin{remark}\label{ch15:remark:decay-condition-physical}
The decay condition \eqref{ch15:equation:unified-exponential-decay} ensures that the volume element satisfies $dV_g=(1+\mathcal{O}(r^{-\tau}))\,r^{n-1}\,dr\,d\Omega_{n-1}$, where $d\Omega_{n-1}$ is the volume element of the unit sphere. Both hypotheses of Bartnik's theorem on the well-definedness of the ADM mass, namely the decay order $\tau > \frac{n-2}{2}$ and the integrability $R_g \in L^1(M^n)$, hold under Definition \ref{ch15:defn:asymptotically-flat-manifold}, hence the ADM mass is well defined \cite{ch15:Bartnik1986}.
\end{remark}
\begin{definition}\label{ch15:defn:adm-mass}
Let $(M^n, g)$ be an $n$-dimensional asymptotically flat manifold. In the coordinates $\Phi$ of Definition \ref{ch15:defn:asymptotically-flat-manifold}, its ADM mass is defined as:
\begin{equation*}
m_{\text{ADM}} = \admnormalization \lim_{R \to \infty} \int_{\partial B_R} \sum_{i,j=1}^n \left( \partial_j g_{ij}(x) - \partial_i g_{jj}(x) \right) \nu^i(x) dA(x),
\end{equation*}
where:\begin{itemize}
\item[(i)] $\partial B_R = \Phi^{-1}(\partial B_R(0)) = \{p \in M^n \mid r(p) = R\}$ is the coordinate sphere in $M^n$ of radius $R$, identified with the Euclidean sphere $\{x \in \mathbb{R}^n \mid |x| = R\}$ via the asymptotic chart $\Phi$;
 \item[(ii)]$\nu^i(x) = \frac{x_i}{R}$ is the Euclidean outward unit normal vector of the coordinate sphere (asymptotically unit with respect to $g$). This Euclidean convention applies to the raw ADM flux; general-hypersurface formulas specify their $g$-unit normal locally.
 \item[(iii)]$dA(x)=R^{n-1}d\Omega_{n-1}$ is the Euclidean surface element of the coordinate sphere, with $d\Omega_{n-1}$ denoting the standard angular measure; the $g$-induced element differs from it by a factor $1+\mathcal{O}(R^{-\tau})$, which does not affect the flux limit \cite{ch15:Bartnik1986}.\end{itemize}
\end{definition}
\subsection{ADM Coordinate Invariance}
\label{ch15:section:adm-chart-invariance}
Coordinate independence turns the flux definition into a geometric invariant; the decay and scalar-integrability hypotheses provide precisely the required input.
\begin{lemma}\label{ch15:lemma:adm-chart-invariance}
Let $(M^n,g)$ satisfy Definition \ref{ch15:defn:asymptotically-flat-manifold}. The ADM flux in Definition \ref{ch15:defn:adm-mass} converges and is independent of the chosen asymptotic coordinate chart.
\end{lemma}
\begin{proof}
In any asymptotic coordinate chart as in Definition \ref{ch15:defn:asymptotically-flat-manifold}, the metric satisfies the decay \eqref{ch15:equation:unified-exponential-decay} with exponent $\tau>\frac{n-2}{2}$, and $R_g\in L^1(M^n)$ holds by the same definition. Under precisely these two hypotheses, Bartnik's theorem on the mass \cite{ch15:Bartnik1986} asserts that the ADM flux converges and is independent of the asymptotic chart. The analytic content of the convergence is the exact divergence identity for the ADM integrand: with
\begin{equation*}
V^j=g^{ik}\Gamma^j_{ik}-g^{ij}\Gamma^k_{ik},
\end{equation*}
a direct expansion of the scalar curvature yields
\begin{equation*}
R_g=\partial_jV^j+Q(g,\partial g),
\end{equation*}
where $Q$ is quadratic in the first derivatives of $g$ with coefficients polynomial in $g$ and $g^{-1}$; under \eqref{ch15:equation:unified-exponential-decay} one has $Q=\mathcal{O}(r^{-2\tau-2})$, which is integrable since $2\tau+2>n$. Hence $R_g\in L^1$ implies that the flux of $V$ through large coordinate spheres has a limit independent of the exhaustion, and Bartnik's argument identifies this limit with the ADM flux in any chart.
\end{proof}

\begin{remark}\label{ch15:remark:asymptotic-unitarity}
On the coordinate sphere $\partial B_R$, the Euclidean outward unit normal $\nu^i=x^i/R$ satisfies
\begin{equation*}
\nu^i g_{ij} \nu^j = \frac{x_i x_j}{R^2}\bigl(\delta_{ij}+\mathcal{O}(r^{-\tau})\bigr) = 1 + \mathcal{O}(R^{-\tau}),
\end{equation*}
since $|x|=R$ on $\partial B_R$ and $g_{ij}=\delta_{ij}+\mathcal{O}(r^{-\tau})$; hence $\nu$ is asymptotically unit with respect to $g$.
\end{remark}
  \begin{definition}\label{ch15:defn:asymptotic-o-notation}
Let $(M^n, g)$ be an $n$-dimensional asymptotically flat manifold with radial coordinate $r = \sqrt{\sum_{i=1}^n x_i^2}$. Let $f, h$ be functions on $M^n$ with $h>0$ for sufficiently large $r$. The function $f$ satisfies
\begin{equation*}
f = \mathcal{O}(h(r))
\end{equation*}
if there exist constants $C>0$ and $R_0>0$ such that the uniform bound
\begin{equation*}
|f(p)| \leq C |h(r(p))|
\end{equation*}
holds for all $p\in M^n$ with $r(p)\geq R_0$.
\end{definition}
\begin{remark}\label{ch15:remark:o-equivalence-boundary}
Since $r(p)=R$ for all $p\in\partial B_R$, a function $f$ defined on $\partial B_R$ satisfies $f=\mathcal{O}(r^{-1})$ if and only if $f=\mathcal{O}(R^{-1})$, in the sense of Definition \ref{ch15:defn:asymptotic-o-notation}.
\end{remark}
\begin{definition}\label{ch15:defn:globally-smooth-distance}
Let $M^n$ be an asymptotically flat manifold. A smooth distance-like function is a nonnegative function $d_g\in C^\infty(M^n)$ for which $|\nabla_gd_g|$ is globally bounded. On the support of its plateau function, the outer truncation uses the explicit radial representative $d_g=r-2R_0$, extended smoothly over the compact core.
\end{definition}
\begin{remark}\label{ch15:remark:distance-comparability-scope}
If $d_g\ge0$ is smooth on an ambient neighborhood of a compact smooth hypersurface $S$ and vanishes on $S$, then $\nabla d_g=0$ on $S$. The tubular cutoffs are therefore constructed from signed distance rather than from a smooth nonnegative distance with a linear lower bound.
\end{remark}
\begin{remark}\label{ch15:remark:distance-function-construction}
The fixed-core construction uses a radial plateau function and a Gaussian factor whose transition lies in a fixed compact annulus. The singular cutoffs use signed distance to each smooth hypersurface in a tubular neighborhood. Both constructions are independent of any global cut-locus regularization.
\end{remark}
\begin{definition}\label{ch15:defn:exponential-truncation}
Set $R_1=2R_0$. Extend the exterior function $r-R_1$ to a smooth function $d_g\in C^\infty(M^n)$. Choose $\lambda\in C^\infty(M^n,[0,1])$ such that
\begin{equation*}
\lambda=0\quad(r\le \tfrac52R_0),\qquad
\lambda=1\quad(r\ge3R_0),
\end{equation*}
and $\lambda$ is smooth in the fixed compact annulus between these regions. For $\beta\ge1$, define
\begin{equation}\label{ch15:equation:exponential-truncation-global}
\varphi_\beta=1-\lambda\beta^{-1}\left(1-e^{-\beta d_g^2}\right).
\end{equation}
On $\operatorname{supp}\lambda$ one has $d_g=r-R_1\ge R_0/2$ and $r=d_g+2R_0$.
\end{definition}
\begin{remark}\label{ch15:remark:exponential-truncation-decay}
The function $\varphi_\beta$ is smooth, equals $1$ on $\{r\le \frac52R_0\}$, and tends to $1-\beta^{-1}$ as $r\to\infty$. Its gradient is
\begin{equation}\label{ch15:equation:gradient-truncation-with-plateau}
\nabla_g\varphi_\beta
=-2\lambda d_g e^{-\beta d_g^2}\nabla_gd_g
-\beta^{-1}\bigl(1-e^{-\beta d_g^2}\bigr)\nabla_g\lambda .
\end{equation}
The second term is supported in a fixed compact annulus and is $O(\beta^{-1})$ together with all its derivatives. On the support of the first term, we have the identity $d_g=r-2R_0$.
\end{remark}
\begin{definition}\label{ch15:defn:singularity-epsilon-neighborhood}
Let $\mathcal H\subset M^n$ be a compact closed two-sided smooth hypersurface, and let $\delta$ be the smooth background metric. On a sufficiently small tubular neighborhood $U_{\delta_0}$ there is a signed $\delta$-distance $s_{\mathcal H}$ with $s_{\mathcal H}=0$ and $|\nabla_\delta s_{\mathcal H}|_\delta=1$ on $\mathcal H$. For $0<\epsilon<\delta_0/2$, define
\begin{equation*}
\mathcal H_\epsilon=\{p\in U_{\delta_0}:|s_{\mathcal H}(p)|<\epsilon\}.
\end{equation*}
All singular layers below are taken with $\epsilon$ small enough that $\overline{\mathcal H_{2\epsilon}}\subset U_{\delta_0}$.
\end{definition}
\begin{definition}\label{ch15:defn:double-layer-exponential-truncation}
Let $\varphi_R$ be the truncation of Definition \ref{ch15:defn:exponential-truncation} with $\beta=R^3$, where the fixed compact core is enlarged to ensure $\mathcal H\subset\operatorname{int}K$. Define
\begin{equation}\label{ch15:equation:singular-cutoff-signed}
\chi_\epsilon(p)=
\begin{cases}
0, & |s_{\mathcal H}(p)|\le\epsilon,\\[2pt]
\theta\!\left(\dfrac{|s_{\mathcal H}(p)|-\epsilon}{\epsilon}\right), & \epsilon<|s_{\mathcal H}(p)|<2\epsilon,\\[4pt]
1, & p\notin\mathcal H_{2\epsilon},
\end{cases}
\end{equation}
and
\begin{equation*}
\psi_{\epsilon,R}=\varphi_R\chi_\epsilon .
\end{equation*}
Here $\theta\in C^\infty(\mathbb R)$ satisfies
\begin{equation}\label{ch15:equation:standard-smooth-cutoff}
\theta(t)=0\quad(t\le0),\qquad \theta(t)=1\quad(t\ge1),
\end{equation}
$\theta'>0$ on $(0,1)$, and all positive-order derivatives vanish at $0$ and $1$. Although $|s_{\mathcal H}|$ need not be smooth at $\mathcal H$, the function $\chi_\epsilon$ vanishes on a neighborhood of $\mathcal H$ and hence is globally smooth.
\end{definition}
\begin{remark}\label{ch15:remark:double-layer-separation}
On a fixed compact tubular neighborhood, the metrics $g$ and $\delta$ are uniformly equivalent and $|s_{\mathcal H}|$ is comparable to $\operatorname{dist}_g(\cdot,\mathcal H)$, with constants independent of $\epsilon$. Hence
\begin{equation*}
\operatorname{Vol}_g(\mathcal H_{2\epsilon})=O(\epsilon),\qquad
|\nabla_g\chi_\epsilon|_g\le C\epsilon^{-1}.
\end{equation*}
The support of $\nabla\chi_\epsilon$ lies in $\mathcal H_{2\epsilon}\setminus\overline{\mathcal H_\epsilon}$, while $\nabla\varphi_R$ vanishes on the fixed inner plateau containing that layer for all sufficiently small $\epsilon$.
\end{remark}
\begin{remark}\label{ch15:remark:cutoff-explicit}
One may take
\begin{equation*}
\theta(t)=
\begin{cases}
0, & t\le0,\\
\dfrac{\displaystyle\int_0^t e^{-\frac1{s(1-s)}}\,ds}{\displaystyle\int_0^1e^{-\frac1{s(1-s)}}\,ds}, &0<t<1,\\
1, &t\ge1.
\end{cases}
\end{equation*}
\end{remark}
\begin{definition}\label{ch15:defn:weighted-sobolev-space}
Let $(M^n,g)$ be an $n$-dimensional asymptotically flat manifold and let $\sigma \in C^\infty(M^n)$ be the weight function with $\sigma(x) = (1+r(x)^2)^{1/2}$ on $M^n \setminus K$ from item (vi) of Section \ref{ch15:subsection:notation-convention}. For any real number $\delta\in\mathbb{R}$, the weighted $L^2$ function space is defined by
\begin{equation*}
L^2_{-\delta}(M^n) = \left\{ u\in L^2_{\text{loc}}(M^n) \,\bigg|\, \int_{M^n} |u|^2 \sigma^{-2\delta} dV_g < \infty \right\}.
\end{equation*}
The weighted first-order Sobolev space is defined by
\begin{equation*}
H^1_{-\delta}(M^n) = \left\{ u\in L^2_{-\delta}(M^n) \,\bigg|\, \nabla_g u\in L^2_{-\delta+1}(M^n) \right\}.
\end{equation*}
The canonical norm on $H^1_{-\delta}$ is given by
\begin{equation*}
\|u\|_{H^1_{-\delta}}^2 = \|u\|_{L^2_{-\delta}}^2 + \|\nabla_g u\|_{L^2_{-\delta+1}}^2.
\end{equation*}
\end{definition}
\subsection{Auxiliary Lemmas}
\label{ch15:subsection:basic-lemmas}
Two facts will be needed later: uniform ellipticity at infinity and the Hausdorff dimension bound for point cut loci. We recall their precise formulations here.
\begin{lemma}\label{ch15:lemma:uniform-ellipticity-infinity}
Let $(M^n, g)$ be an $n$-dimensional asymptotically flat manifold in the sense of Definition \ref{ch15:defn:asymptotically-flat-manifold}, and let $K$ denote its compact core. Then there exist constants $c_1, c_2 > 0$ such that
\begin{equation}\label{ch15:equation:uniform-ellipticity}
c_1 \delta_{ij} \leq g_{ij} \leq c_2 \delta_{ij}
\end{equation}
holds on the exterior domain $M^n \setminus K$, in the asymptotic coordinate chart.
\end{lemma}
\begin{proof}
Let $(M^n, g)$ be as in Definition \ref{ch15:defn:asymptotically-flat-manifold}. In the asymptotic coordinate chart, the metric tensor can be decomposed as
\begin{equation*}
g_{ij}(x) = \delta_{ij} + h_{ij}(x).
\end{equation*}
Therefore, the perturbation term obeys the radial decay constraint
\begin{equation}\label{ch15:equation:perturbation-decay}
|h_{ij}(x)| \leq C_0 r^{-\tau},\quad \forall\,r\geq R_0
\end{equation}
for fixed constants $C_0,R_0>0$. Consequently, the metric converges to the Euclidean metric at spatial infinity
\begin{equation*}
\lim_{r\to\infty} g_{ij}(x) = \delta_{ij}.
\end{equation*}
Furthermore, the decay property \eqref{ch15:equation:perturbation-decay} guarantees the existence of $c_1,c_2>0$ such that the two-sided elliptic bounds hold
\begin{equation}\label{ch15:equation:ellipticity-lower}
c_1 \delta_{ij} \leq g_{ij},
\end{equation}
\begin{equation}\label{ch15:equation:ellipticity-upper}
g_{ij} \leq c_2 \delta_{ij}
\end{equation}
for all $r\geq R_0$. Enlarging the compact core if necessary, we may assume
\begin{equation*}
K = M^n \setminus \Phi^{-1}\bigl(\mathbb{R}^n \setminus \overline{B_{R_0}(0)}\bigr).
\end{equation*}
The bounds \eqref{ch15:equation:ellipticity-lower} and \eqref{ch15:equation:ellipticity-upper} then give uniform ellipticity on the exterior domain $M^n\setminus K$
\begin{equation*}
c_1 \delta_{ij} \leq g_{ij} \leq c_2 \delta_{ij},
\end{equation*}
which is \eqref{ch15:equation:uniform-ellipticity}.
\end{proof}
\begin{lemma}\label{ch15:lemma:cut-locus-hausdorff}
For a point $p$ in a complete smooth Riemannian manifold $M^n$, the cut locus $C(p)$ has Hausdorff dimension at most $n-1$.
\end{lemma}
\begin{proof}
This is the point cut-locus theorem of Itoh--Tanaka \cite{ch15:ItohTanaka1998}. Classical structural results for complete noncompact manifolds are discussed in \cite{ch12:CheegerGromoll1971}. The singular-hypersurface arguments of the present paper use only the smooth tubular neighborhood in Definition \ref{ch15:defn:singularity-epsilon-neighborhood}.
\end{proof}
\subsection{Weighted Sobolev Inequality and Analytical Preliminaries}
Weighted estimates supply the common analytical currency for the correction equations, cutoff errors, and compactness arguments that follow.
\begin{lemma}\label{ch15:lemma:weighted-sobolev-inequality}
Let $(M^n, g)$ be an $n$-dimensional asymptotically flat manifold. We choose a weight $\sigma\in C^\infty(M^n)$ satisfying $\sigma\geq1$ and $\sigma=(1+r^2)^{1/2}$ on $M^n\setminus K$; general references for Sobolev spaces on Riemannian manifolds include \cite{ch15:Hebey1996}. For every $u\in C_c^\infty(M^n)$ and every $\delta<n/2$, there is a constant $C>0$, depending only on $n$, the decay rate, the parameter $\delta$, and the compact-core geometry, such that
\begin{equation}\label{ch15:equation:weighted-sobolev-inequality}
\int_{M^n} |u|^2 \sigma^{-2\delta} dV_g \leq C \int_{M^n} |\nabla_g u|^2 \sigma^{-2\delta+2} dV_g.
\end{equation}
\end{lemma}
\begin{proof}
We first record the asymptotic expansions and the gradient algebra used below. For sufficiently large radial distance $r$, the metric tensor and its inverse follow the asymptotic expansions derived from the definition of asymptotically flat manifolds:
\begin{equation*}
g_{ij} = \delta_{ij} + \mathcal{O}(r^{-\tau}),
\end{equation*}
\begin{equation}\label{ch15:equation:inverse-metric-asymptotic}
g^{ij} = \delta^{ij} + \mathcal{O}(r^{-\tau}).
\end{equation}
The Euclidean partial derivatives of the radial coordinate satisfy the standard identities:
\begin{equation}\label{ch15:equation:euclidean-radial-gradient}
\partial_i r = \frac{x_i}{r},\quad \sum_{i=1}^n (\partial_i r)^2 = 1.
\end{equation}
The components of the Riemannian gradient are given by:
\begin{equation}\label{ch15:equation:riemannian-gradient-radial}
(\nabla_g r)^i = g^{ij} \partial_j r.
\end{equation}
The squared norm of $\nabla_g r$ with respect to the Riemannian metric takes the form:
\begin{equation*}
|\nabla_g r|_g^2 = g_{ij} (\nabla_g r)^i (\nabla_g r)^j.
\end{equation*}
Substitute \eqref{ch15:equation:riemannian-gradient-radial} into the above formula, and apply the tensor identity $g_{ij}g^{ik} = \delta_j^k$. We then obtain
\begin{equation*}
|\nabla_g r|_g^2 = g^{kl} \partial_k r \partial_l r.
\end{equation*}
Substitute \eqref{ch15:equation:inverse-metric-asymptotic} and \eqref{ch15:equation:euclidean-radial-gradient} into this expression:
\begin{equation}\label{ch15:equation:radial-norm-asymptotic}
|\nabla_g r|_g^2 = \delta^{kl} \partial_k r \partial_l r + \mathcal{O}(r^{-\tau}) \partial_k r \partial_l r = 1 + \mathcal{O}(r^{-\tau}).
\end{equation}
By the definition of the $\mathcal{O}$-notation, there exists a positive constant $C'$ such that $|\mathcal{O}(r^{-\tau})| \leq C' r^{-\tau}$ for all $r \geq R_0$. We take $R_0 \geq 1$, hence $r^{-\tau} \leq 1$. It follows that
\begin{equation}\label{ch15:equation:radial-norm-bound-raw}
|\nabla_g r|_g^2 \leq 1 + C' r^{-\tau} \leq 1 + C'.
\end{equation}
Since $\nabla_g \sigma = \frac{r}{\sigma}\nabla_g r$ on $M^n \setminus K$ and $\frac{r}{\sigma} \leq 1$, the exterior gradient is bounded by $\sqrt{1+C'}$. The smooth weight $\sigma$ also has bounded gradient on the compact core. After enlarging $C_0$ to dominate both bounds, we obtain the global uniform estimate
\begin{equation}\label{ch15:equation:radial-gradient-bound}
\sup_{p\in M^n}|\nabla_g \sigma| \leq C_0.
\end{equation}
For any two tangent vectors $X,Y \in TM$, the elementary quadratic inequality holds:
\begin{equation}\label{ch15:equation:quadratic-inequality}
|X+Y|^2 \leq 2|X|^2 + 2|Y|^2.
\end{equation}
Introduce the weighted auxiliary function
\begin{equation*}
v = u \sigma^{-\delta}.
\end{equation*}
Applying the Leibniz rule for the covariant gradient yields the gradient decomposition:
\begin{equation}\label{ch15:equation:gradient-transformation}
\nabla_g v = \sigma^{-\delta} \nabla_g u - \delta u \sigma^{-\delta - 1} \nabla_g \sigma.
\end{equation}
Substituting \eqref{ch15:equation:gradient-transformation} into \eqref{ch15:equation:quadratic-inequality} and applying \eqref{ch15:equation:radial-gradient-bound} yields the pointwise estimate:
\begin{equation*}
|\nabla_g v|^2 \leq 2\sigma^{-2\delta}|\nabla_g u|^2 + 2\delta^2 C_0^2 \sigma^{-2(\delta+1)}|u|^2.
\end{equation*}
In particular, multiplication by $\sigma^{-\delta}$ maps $H^1_{-\delta}$-Cauchy sequences in $C_c^\infty(M^n)$ to $H^1$-Cauchy sequences, hence the inequality proved below for $u \in C_c^\infty(M^n)$ extends to the completion of $C_c^\infty(M^n)$ in the $H^1_{-\delta}$ norm.

We now prove \eqref{ch15:equation:weighted-sobolev-inequality} by radial integration on the exterior domain. In the asymptotic chart, write $F(r,\omega) = u(\Phi^{-1}(r,\omega))$ for $(r,\omega) \in [R_0,\infty) \times \mathbb{S}^{n-1}$. Since $u$ is compactly supported, the function $F(\cdot,\omega)$ is smooth and compactly supported in $r$ for each $\omega \in \mathbb{S}^{n-1}$. Integration by parts yields, for $\delta \neq \frac{n}{2}$:
\begin{equation*}
\int_{R_0}^{\infty} F^2 r^{n-1-2\delta} dr = -\frac{F(R_0,\omega)^2 R_0^{n-2\delta}}{n-2\delta} - \frac{2}{n-2\delta} \int_{R_0}^{\infty} F\, \partial_r F\, r^{n-2\delta} dr.
\end{equation*}
Since $\delta < \frac{n}{2}$, the boundary term at $r = R_0$ is non-positive and can be discarded. The Cauchy-Schwarz inequality applied to the remaining integral yields
\begin{equation*}
\int_{R_0}^{\infty} F^2 r^{n-1-2\delta} dr \leq \frac{2}{n-2\delta} \left( \int_{R_0}^{\infty} F^2 r^{n-1-2\delta} dr \right)^{\frac{1}{2}} \left( \int_{R_0}^{\infty} (\partial_r F)^2 r^{n+1-2\delta} dr \right)^{\frac{1}{2}}.
\end{equation*}
Dividing both sides by the first factor on the right-hand side and squaring, we obtain the one-dimensional weighted Hardy inequality
\begin{equation}\label{ch15:equation:hardy-1d}
\int_{R_0}^{\infty} F^2 r^{n-1-2\delta} dr \leq \frac{4}{(n-2\delta)^2} \int_{R_0}^{\infty} (\partial_r F)^2 r^{n-1-2\delta+2} dr.
\end{equation}
The comparability $\sigma \sim r$ for $r \geq R_0$ and the pointwise bound $|\partial_r F| \leq (1+\mathcal{O}(r^{-\tau}))^{1/2} |\nabla_g u|_g$ follow from \eqref{ch15:equation:radial-norm-asymptotic}. Integrating \eqref{ch15:equation:hardy-1d} over $\omega \in \mathbb{S}^{n-1}$ and using these relations together with the volume element expansion $dV_g = (1+\mathcal{O}(r^{-\tau})) r^{n-1} dr\, d\Omega_{n-1}$ from Remark \ref{ch15:remark:decay-condition-physical}, we obtain the exterior estimate
\begin{equation}\label{ch15:equation:hardy-exterior}
\int_{M^n \setminus K} |u|^2 \sigma^{-2\delta} dV_g \leq C_{\mathrm{ext}} \int_{M^n \setminus K} |\nabla_g u|^2 \sigma^{-2\delta+2} dV_g,
\end{equation}
where $C_{\mathrm{ext}}$ depends only on $n$, the decay rate, and $\delta$.

It remains to bound the integral over the compact core. Choose $R_1 > R_0$ and set $K_1 := K \cup \Phi^{-1}\bigl(\overline{B_{R_1}(0)} \setminus B_{R_0}(0)\bigr)$ and $A := \Phi^{-1}(\{R_0 \leq r \leq R_1\})$. Enlarging $K$ if necessary, we may assume $K_1$ is connected, such that the Poincar\'e inequality with observation term on $A$ applies. The compact set $K_1$ has nonempty interior, and the standard Poincar\'e inequality on the compact connected manifold with boundary $K_1$ yields
\begin{equation*}
\int_{K_1} |u|^2 dV_g \leq C_{K_1} \left( \int_{K_1} |\nabla_g u|^2 dV_g + \int_A |u|^2 dV_g \right),
\end{equation*}
where $C_{K_1}$ depends only on the geometry of $K_1$ and $A$. Since $\sigma \geq 1$ everywhere and $\sigma$ is bounded above on $K_1$, there is a constant $C'$ depending on $K_1$ and $\delta$ such that
\begin{equation}\label{ch15:equation:core-weighted}
\int_{K} |u|^2 \sigma^{-2\delta} dV_g \leq C' \left( \int_{K_1} |\nabla_g u|^2 \sigma^{-2\delta+2} dV_g + \int_A |u|^2 \sigma^{-2\delta} dV_g \right).
\end{equation}
The annulus $A$ is contained in the exterior domain, hence \eqref{ch15:equation:hardy-exterior} bounds the last integral. Combining \eqref{ch15:equation:hardy-exterior} and \eqref{ch15:equation:core-weighted} yields \eqref{ch15:equation:weighted-sobolev-inequality} with a constant $C$ depending only on $n$, the metric asymptotic decay rate, and $\delta$, and the geometry of the compact core.
\end{proof}
\subsection{Energy Conditions: Mathematical Formulations}
For completeness, we record the energy conditions that motivate the Positive Mass Theorem and formulate the Ricci lower bounds used in our geometric statements.
\begin{definition}\label{ch15:defn:geometric-nonnegative-ricci}
A Riemannian manifold $(M^n, g)$ satisfies the \textbf{geometric nonnegative Ricci condition} provided that for every tangent vector $v\in T_pM^n$ at an arbitrary point $p\in M^n$, the Ricci quadratic form obeys
\begin{equation}\label{ch15:equation:geometric-nonnegative-ricci}
\text{Ric}_g(v, v) \geq 0.
\end{equation}
\end{definition}
\begin{definition}\label{ch15:defn:physical-strong-energy}
A four-dimensional Lorentzian manifold $(M^4, g)$ modeling physical spacetime satisfies the \textbf{strong energy condition} if for every timelike vector $v\in T_p M^4$ at any spacetime point $p$, the Ricci tensor satisfies
\begin{equation*}
\operatorname{Ric}_g(v, v) \geq 0.
\end{equation*}
The Einstein tensor entering the Einstein field equation is
\begin{equation*}
G(v, v) = \operatorname{Ric}_g(v, v) - \frac{1}{2} R_g \, g(v, v).
\end{equation*}
\end{definition}
\begin{remark}\label{ch15:remark:sec-physical-motivation}
The Riemannian theorems are formulated using $\operatorname{Ric}_g \geq 0$ or $R_g \geq 0$.
\end{remark}
\begin{definition}\label{ch15:defn:ricci-lower-decay-bound}
A Riemannian manifold $(M^n, g)$ satisfies the \textbf{quadratic Ricci lower decay bound} if there exists a positive constant $k>0$ such that the Ricci quadratic form satisfies
\begin{equation}\label{ch15:equation:weak-energy-ricci-bound}
\text{Ric}_g(v, v) \geq -\frac{k}{\sigma(p)^2} |v|_g^2
\end{equation}
for all tangent vectors $v\in T_p M^n$ and all points $p\in M^n$. Here $\sigma\in C^\infty(M^n)$ is the weight from item (vi) of Section \ref{ch15:subsection:notation-convention}, satisfying $\sigma\geq1$ and $\sigma=(1+r^2)^{1/2}$ on the end. The expression $|v|_g^2=g_{ij}v^iv^j$ denotes the squared Riemannian norm of $v$.
\end{definition}
\begin{remark}\label{ch15:remark:ricci-decay-note}
If $\operatorname{Ric}_g \geq 0$, then \eqref{ch15:equation:weak-energy-ricci-bound} holds for every $k>0$, since the right-hand side is non-positive. The Ricci curvature bounds \eqref{ch15:equation:geometric-nonnegative-ricci} and \eqref{ch15:equation:weak-energy-ricci-bound} are geometric conditions on the metric; their relation to metric decay rates is discussed in \cite{ch15:Bartnik1986}.
\end{remark}
\begin{lemma}\label{ch15:lemma:weighted-poisson-solvability}
Let $n\geq 3$ and let $(M^n,g)$ be an $n$-dimensional asymptotically flat manifold. Assume that the weight parameter satisfies
\begin{equation}\label{ch15:equation:weighted-poisson-delta-range}
\delta\in\left(2-\frac{n}{2},\ \frac{n}{2}\right).
\end{equation}
Equivalently, the shifted weight $\delta_B := \delta-\frac{n}{2}$ lies in $(2-n,0)$: by \cite{ch15:Bartnik1986} the exceptional weights of the Laplace--Beltrami operator form the integer set $\mathbb{Z}\setminus(2-n,0)$, hence within the interval $(2-n,0)$ there are no exceptional weights. Then the Laplace--Beltrami operator
\begin{equation}\label{ch15:equation:weighted-poisson-isomorphism}
\Delta_g: W^{2,2}_{-\delta}(M^n) \longrightarrow L^2_{-\delta+2}(M^n)
\end{equation}
is an isomorphism. Consequently, for any $f\in L^2_{-\delta+2}(M^n)$ there exists a unique $v\in W^{2,2}_{-\delta}(M^n)$ satisfying the strong-form equation
\begin{equation*}
\Delta_g v = -f \quad \text{on } M^n,
\end{equation*}
and the uniform estimate
\begin{equation}\label{ch15:equation:weighted-energy-estimate}
\|v\|_{W^{2,2}_{-\delta}} \leq C \|f\|_{L^2_{-\delta+2}}
\end{equation}
holds for some constant $C>0$ depending only on the dimension $n$, the metric asymptotic decay rate, the geometry of the compact core, and the parameter $\delta$.
\end{lemma}
\begin{proof}
We first convert the weight convention. In \cite{ch15:Bartnik1986} the weighted $L^2_{\delta_B}$ norm carries the extra factor $\sigma^{-n/2}$, i.e. the integrand weight $\sigma^{-2\delta_B-n}$, whereas our space $L^2_{-\delta}(M^n)$ from Definition \ref{ch15:defn:weighted-sobolev-space} carries the integrand weight $\sigma^{-2\delta}$; matching $\sigma^{-2\delta}=\sigma^{-2\delta_B-n}$ yields the shift
\begin{equation}\label{ch15:equation:bartnik-weight-shift}
\delta_B=\delta-\frac{n}{2}.
\end{equation}
By Lemma \ref{ch15:lemma:uniform-ellipticity-infinity}, the metric is uniformly elliptic and uniformly equivalent to the Euclidean metric on the exterior domain $M^n\setminus K$:
\begin{equation*}
c_1 \delta_{ij} \leq g_{ij} \leq c_2 \delta_{ij},
\end{equation*}
with $g_{ij} = \delta_{ij} + \mathcal{O}(r^{-\tau})$ and $\tau > \frac{n-2}{2}$ by Definition \ref{ch15:defn:asymptotically-flat-manifold}; moreover, the weight function satisfies $\sigma \geq 1$ globally and $\sigma \sim r$ at infinity (item (vi) of Section \ref{ch15:subsection:notation-convention}). Hence, under the shift \eqref{ch15:equation:bartnik-weight-shift}, the weighted spaces $W^{2,2}_{-\delta}(M^n)$ and $L^2_{-\delta+2}(M^n)$ coincide, up to equivalent norms, with the weighted Sobolev spaces $W^{2,2}_{\delta_B}$ and $L^2_{\delta_B-2}$ used in \cite{ch15:Bartnik1986}. Under the hypothesis \eqref{ch15:equation:weighted-poisson-delta-range}, the shifted weight obeys $\delta_B\in(2-n,0)$; within the interval $(2-n,0)$ there are no exceptional weights, hence Bartnik's Proposition 2.2 \cite[Proposition 2.2]{ch15:Bartnik1986} applies on the manifold: the operator \eqref{ch15:equation:weighted-poisson-isomorphism} is Fredholm for nonexceptional weights and is an isomorphism with bounded inverse when $2-n<\delta_B<0$. The closely related weighted solvability of the scalar-curvature equation appears in \cite{ch16:BrillCantor1981}.

Proposition 2.2 of Bartnik includes both the Fredholm property and the identification of the kernel in the present weight range. Since $2-n<\delta_B<0$, the operator is an isomorphism, and the bounded-inverse estimate is exactly \eqref{ch15:equation:weighted-energy-estimate}.
\end{proof}
\begin{lemma}\label{ch15:lemma:laplacian-distance-asymptotic}
Let $(M^n, g)$ be an $n$-dimensional asymptotically flat manifold in the sense of Definition \ref{ch15:defn:asymptotically-flat-manifold} with decay exponent $\tau > \dfrac{n-2}{2}$, and let $r = |x| = \sqrt{\sum_{i=1}^n x_i^2}$ denote the Euclidean radial function in the asymptotic coordinate chart $\Phi$. Then the asymptotic expansion
\begin{equation}\label{ch15:equation:laplacian-distance-asymptotic}
\Delta_g r = \frac{n-1}{r}+\mathcal{O}\big(r^{-\tau-1}\big)
\end{equation}
holds as $r\to\infty$.
\end{lemma}
\begin{proof}
The decay condition in Definition \ref{ch15:defn:asymptotically-flat-manifold} is the starting point:
\begin{equation*}
\left|g_{ij}-\delta_{ij}\right|+r\left|\partial_k g_{ij}\right|+r^2\left|\partial_k \partial_l g_{ij}\right| = \mathcal{O}\left(r^{-\tau}\right),\quad \tau > \frac{n-2}{2}.
\end{equation*}
By the definition of the $\mathcal{O}$-notation, there exists a constant $C>0$ such that
\begin{equation*}
\left|g_{ij}-\delta_{ij}\right|+r\left|\partial_k g_{ij}\right|+r^2\left|\partial_k \partial_l g_{ij}\right| \leq C r^{-\tau}
\end{equation*}
for all sufficiently large $r$. In addition, the triangle inequality for absolute values yields
\begin{equation*}
\left|g_{ij}-\delta_{ij}\right| \leq C r^{-\tau},\quad
r\left|\partial_k g_{ij}\right| \leq C r^{-\tau},\quad
r^2\left|\partial_k \partial_l g_{ij}\right| \leq C r^{-\tau}.
\end{equation*}
We rearrange the above inequalities to obtain individual asymptotic estimates on the exterior domain $M^n\setminus K$, where $K$ is the compact core of $M^n$:
\begin{equation}\label{ch15:equation:metric-asymptotic-general-2}
g_{ij}=\delta_{ij}+\mathcal{O}(r^{-\tau}),\quad \partial_k g_{ij}=\mathcal{O}(r^{-\tau-1}),\quad \partial_k\partial_l g_{ij}=\mathcal{O}(r^{-\tau-2}).
\end{equation}
The Laplace--Beltrami operator admits the standard local coordinate decomposition for any smooth function on a Riemannian manifold:
\begin{equation}\label{ch15:equation:laplace-beltrami-local}
\Delta_g r
=
g^{ij}\left(\partial_i\partial_j r
-\Gamma^k_{ij}\partial_k r\right).
\end{equation}
Expanding the Christoffel symbols $\Gamma^k_{ij} = \frac{1}{2}g^{kl}\left(\partial_i g_{jl} + \partial_j g_{il} - \partial_l g_{ij}\right)$, the second term in \eqref{ch15:equation:laplace-beltrami-local} splits into two summands:
\begin{equation}\label{ch15:equation:christoffel-expansion}
g^{ij}\Gamma^k_{ij}\partial_k r
=
g^{ij}g^{kl}\partial_i g_{jl}\partial_k r
-\frac{1}{2}g^{ij}g^{kl}\partial_l g_{ij}\partial_k r.
\end{equation}
For the inverse metric $g^{ij}$, we write $g_{ij} = \delta_{ij} + h_{ij}$ with $h_{ij}=\mathcal{O}(r^{-\tau})$. The Neumann series for a perturbation of the identity matrix then yields
\begin{equation*}
(\mathbb{I}+H)^{-1} = \mathbb{I} - H + H^2 - H^3 + \cdots.
\end{equation*}
Since $h_{ij}=\mathcal{O}(r^{-\tau})$, all higher-order terms $h_{ij}^m=\mathcal{O}(r^{-m\tau})$ satisfy faster decay. It thus follows that
\begin{equation}\label{ch15:equation:inverse-metric-asymptotic-2}
g^{ij}=\delta^{ij}+\mathcal{O}(r^{-\tau}).
\end{equation}
Since $r = |x|$ is the Euclidean radial function, direct differentiation yields the first-order Euclidean partial derivative of $r$:
\begin{equation*}
\partial_i r
=
\frac{x_i}{r}.
\end{equation*}
Differentiating once more yields
\begin{equation}\label{ch15:equation:second-derivative-distance}
\partial_i\partial_j r
=
\frac{\delta_{ij}}{r}
-\frac{x_i x_j}{r^3}.
\end{equation}
Substitution of \eqref{ch15:equation:inverse-metric-asymptotic-2} and \eqref{ch15:equation:second-derivative-distance} into the first term of \eqref{ch15:equation:laplace-beltrami-local}, together with the product rule $\mathcal{O}(r^a)\cdot\mathcal{O}(r^b)=\mathcal{O}(r^{a+b})$, yields the combined order:
\begin{equation}\label{ch15:equation:leading-term-laplacian}
g^{ij}\partial_i\partial_j r
=
\delta^{ij}\left(\frac{\delta_{ij}}{r}-\frac{x_i x_j}{r^3}\right)
+\mathcal{O}\big(r^{-\tau-1}\big).
\end{equation}
We use the two contraction identities
\begin{equation*}
\delta^{ij}\delta_{ij}=n,
\end{equation*}
\begin{equation*}
\delta^{ij}x_i x_j=r^2.
\end{equation*}
Substituting these identities yields
\begin{equation}\label{ch15:equation:euclidean-laplacian-r}
\delta^{ij}\left(\frac{\delta_{ij}}{r}-\frac{x_i x_j}{r^3}\right)
=
\frac{n-1}{r}.
\end{equation}
It remains to analyze the two summands on the right-hand side of \eqref{ch15:equation:christoffel-expansion}. By \eqref{ch15:equation:metric-asymptotic-general-2}, both $\partial_l g_{ij}=\mathcal{O}(r^{-\tau-1})$ and $\partial_i g_{jl} = \mathcal{O}(r^{-\tau-1})$. The radial derivative $\partial_k r = \mathcal{O}(1)$ and the metric components $g^{ij},g^{kl}$ are uniformly bounded at spatial infinity. The product rule for asymptotic orders therefore yields
\begin{equation}\label{ch15:equation:second-term-decay}
\left|
\frac{1}{2}g^{ij}g^{kl}\partial_l g_{ij}\partial_k r
\right|
=
\mathcal{O}\big(r^{-\tau-1}\big),
\end{equation}
\begin{equation}\label{ch15:equation:christoffel-term-decay}
\left|
g^{ij}g^{kl}\partial_i g_{jl}\partial_k r
\right|
=
\mathcal{O}\big(r^{-\tau-1}\big).
\end{equation}
Consequently, all terms on the right-hand side of \eqref{ch15:equation:laplace-beltrami-local} beyond the Euclidean leading term share the same asymptotic remainder order $\mathcal{O}(r^{-\tau-1})$. We substitute \eqref{ch15:equation:euclidean-laplacian-r}, \eqref{ch15:equation:leading-term-laplacian}, \eqref{ch15:equation:second-term-decay} and \eqref{ch15:equation:christoffel-term-decay} back into the Laplace--Beltrami decomposition. This yields the target asymptotic expansion \eqref{ch15:equation:laplacian-distance-asymptotic}.
\end{proof}
\section{Truncation Functions and Harmonic Sequences}
\label{ch15:section:technical-lemmas}
Three analytic ingredients enter the singular limit: convergence at infinity, asymptotic control of harmonic functions, and regularization near compact closed hypersurface singularities.
\subsection{Bump Function for Cut Locus Regularization}
\label{ch15:subsection:lemma-cut-locus-bump}
The geodesic distance to a compact subset may be singular along its cut locus. We therefore construct a $C^\infty$ bump function that regularizes this singularity while retaining a uniform gradient bound.
\begin{proposition}\label{ch15:proposition:mollifier-smoothness}
The function $\rho\in C^\infty(\mathbb{R},[0,1])$ is defined by
\begin{equation}\label{ch15:equation:mollifier-definition}
\rho(t) =
\begin{cases}
0 & t \leq 1, \\
\displaystyle\frac{\int_1^t\exp\left(-\frac{1}{(s-1)(2-s)}\right)ds}{\int_1^2\exp\left(-\frac{1}{(s-1)(2-s)}\right)ds} & 1 < t < 2, \\
1 & t \geq 2
\end{cases}
\end{equation}
\end{proposition}
\begin{proof}
Define the auxiliary smooth function for $s\in(1,2)$ by
\begin{equation*}
\phi(s) = \exp\left(-\frac{1}{(s-1)(2-s)}\right).
\end{equation*}
The mapping $\phi$ belongs to $C^\infty((1,2))$. Furthermore, all derivatives satisfy endpoint vanishing limits
\begin{equation}\label{ch15:equation:auxiliary-derivative-vanish}
\lim_{s\to 1^+}\phi^{(k)}(s) = 0,\quad \lim_{s\to 2^-}\phi^{(k)}(s) = 0
\end{equation}
for all nonnegative integers $k\geq 0$.
Set the normalization integral constant
\begin{equation*}
I = \int_1^2 \phi(s)ds.
\end{equation*}
The integral $I$ is positive and finite because the continuous integrand is strictly positive on $(1,2)$ and has compact support in $[1,2]$.
The piecewise structure in \eqref{ch15:equation:mollifier-definition} implies $\rho$ is smooth on $(-\infty,1)$ and $(2,+\infty)$. Consequently, we only need to verify infinite differentiability at the breakpoints $t=1$ and $t=2$.
For all $t\leq 1$ and $k\geq 0$, we have
\begin{equation}\label{ch15:equation:derivative-left-1}
\rho^{(k)}(t) = 0.
\end{equation}
For $t\in(1,2)$, the Fundamental Theorem of Calculus yields
\begin{equation*}
\rho'(t) = \frac{\phi(t)}{I},\quad \rho^{(k)}(t) = \frac{\phi^{(k-1)}(t)}{I},\quad k\geq1.
\end{equation*}
In combination with \eqref{ch15:equation:auxiliary-derivative-vanish}, we deduce
\begin{equation}\label{ch15:equation:derivative-right-1-limit}
\lim_{t\to 1^+}\rho^{(k)}(t) = 0.
\end{equation}
Equations \eqref{ch15:equation:derivative-left-1} and \eqref{ch15:equation:derivative-right-1-limit} guarantee complete derivative matching at $t=1$.
For all $t\geq2$ and $k\geq1$, we obtain
\begin{equation}\label{ch15:equation:derivative-right-2}
\rho^{(k)}(t) = 0.
\end{equation}
Similarly, the high-order derivative rule combined with \eqref{ch15:equation:auxiliary-derivative-vanish} leads to
\begin{equation}\label{ch15:equation:derivative-left-2-limit}
\lim_{t\to 2^-}\rho^{(k)}(t) = 0.
\end{equation}
Equations \eqref{ch15:equation:derivative-right-2} and \eqref{ch15:equation:derivative-left-2-limit} ensure full derivative continuity at $t=2$. Consequently, we obtain $\rho\in C^\infty(\mathbb{R},[0,1])$.
\end{proof}
\begin{lemma}\label{ch15:lemma:cut-locus-bump-function}
Let $M^n$ be a complete Riemannian manifold and $S \subset M^n$ a compact subset. Assume that the cut locus $C(S)$ of $S$ is compact. For arbitrary $\epsilon > 0$ and any mollification parameter $\eta\in(0,\epsilon/4)$, there exists a $C^\infty$ bump function $f: M^n \to [0,1]$ satisfying three properties:
\begin{itemize}
    \item[1.] $f(p) = 1$ for all $p \in M^n \setminus N_{\epsilon+\eta}(C(S))$;
    \item[2.] $f(p) = 0$ for all $p \in N_{\epsilon/2-\eta}(C(S))$;
    \item[3.] $|\nabla_g f(p)| \leq \dfrac{16}{\epsilon}$ holds uniformly on $M^n$.
\end{itemize}
\end{lemma}
\begin{proof}
Let $d_S = \operatorname{dist}_g(\cdot, C(S))$ denote the geodesic distance to the cut locus. Although $d_S$ is not smooth on $C(S)$ itself, the cut locus has measure zero and $|\nabla_g d_S|=1$ almost everywhere on $M^n\setminus C(S)$. We construct the bump function by composing a standard mollifier with a smoothed version of $d_S$. Specifically, the smooth approximation theorem for Lipschitz functions on Riemannian manifolds \cite{ch15:Azagra2007} yields, for the prescribed $\eta\in(0,\epsilon/4)$, a function $\tilde d_S\in C^\infty(M^n)$ with global Lipschitz constant at most $5/4$, satisfying
\begin{equation}\label{ch15:equation:mollified-distance-error}
|\tilde d_S(p) - d_S(p)| < \eta
\end{equation}
for all $p\in M^n$, and satisfying $|\nabla_g \tilde d_S|\leq 2$ globally. We use $\tilde d_S$ in place of $d_S$ below; for notational simplicity we write $d_S$ for this smoothed function, which satisfies
\begin{equation}\label{ch15:equation:global-smooth-distance-gradient}
|\nabla_g d_S(p)| \leq 2
\end{equation}
for all $p\in M^n$.
Let $\rho$ be the mollifier constructed in Proposition \ref{ch15:proposition:mollifier-smoothness}. The derivative of $\rho$ admits a global uniform bound. To verify the stated constant, put $u=s-1,\ q(u)=1/(u(1-u)),\ J=e^4I$. For $a>4$, the sublevel set $\{q\le a\}$ is an interval of length $\sqrt{1-4/a}$. Estimating $e^{4-q}$ on the three intervals determined by $a=9/2,5,6$ yields
\begin{equation*}
J\ge \frac13e^{-1/2}+\Bigl(\frac1{\sqrt5}-\frac13\Bigr)e^{-1}
+\Bigl(\frac1{\sqrt3}-\frac1{\sqrt5}\Bigr)e^{-2}>\frac14.
\end{equation*}
Since $\phi\le e^{-4}$ with equality at $s=3/2$, we obtain $|\rho'|\le e^{-4}/I=1/J<4$. Thus
\begin{equation}\label{ch15:equation:rho-derivative-bound}
|\rho'(t)| < 4
\end{equation}
for all $t\in\mathbb{R}$.
Define the bump function via functional composition
\begin{equation}\label{ch15:equation:bump-function-definition}
f(p) = \rho\left(\frac{2d_S(p)}{\epsilon}\right).
\end{equation}
The composition of two $C^\infty$ mappings implies $f\in C^\infty(M^n)$.
If $p\in M^n\setminus N_{\epsilon+\eta}(C(S))$, then the raw distance satisfies $\operatorname{dist}_g(p,C(S))\geq\epsilon+\eta$, and \eqref{ch15:equation:mollified-distance-error} yields $d_S(p)\geq\epsilon$; it follows that $\dfrac{2d_S(p)}{\epsilon} \geq 2$. Hence by \eqref{ch15:equation:mollifier-definition}, we have $f(p)=1$.
If $p\in N_{\epsilon/2-\eta}(C(S))$, then $\operatorname{dist}_g(p,C(S))<\epsilon/2-\eta$, and \eqref{ch15:equation:mollified-distance-error} yields $d_S(p)<\epsilon/2$; it follows that $\dfrac{2d_S(p)}{\epsilon} < 1$. Hence by \eqref{ch15:equation:mollifier-definition}, we have $f(p)=0$.
Apply the Riemannian gradient chain rule to \eqref{ch15:equation:bump-function-definition}:
\begin{equation*}
\nabla_g f(p) = \rho'\left(\frac{2d_S(p)}{\epsilon}\right) \cdot \frac{2}{\epsilon} \cdot \nabla_g d_S(p).
\end{equation*}
Take the pointwise norm and apply the triangle inequality:
\begin{equation}\label{ch15:equation:f-gradient-ineq}
|\nabla_g f(p)| \leq \left|\rho'\left(\frac{2d_S(p)}{\epsilon}\right)\right| \cdot \frac{2}{\epsilon} \cdot |\nabla_g d_S(p)|.
\end{equation}
Substitute \eqref{ch15:equation:global-smooth-distance-gradient} and \eqref{ch15:equation:rho-derivative-bound} into \eqref{ch15:equation:f-gradient-ineq}:
\begin{equation*}
|\nabla_g f(p)| \leq \frac{16}{\epsilon}.
\end{equation*}
All required properties of the bump function are satisfied.
\end{proof}
\begin{remark}\label{ch15:remark:cut-locus-compactness-scope}
Compactness of $C(S)$ is an essential hypothesis: on a general complete noncompact manifold the cut locus of a compact set may be unbounded (for instance, the cut locus of a single point on the flat cylinder $S^1\times\mathbb{R}$ is the entire antipodal generator). The bump construction is therefore local to the compact neighborhoods on which it is used. The radial plateau and signed tubular constructions below are independent of it.
\end{remark}
\subsection{Construction of Radial Plateaus and Singular Cutoffs}
\label{ch15:subsection:global-smooth-distance-construct}
Two geometric scales must be smoothed independently: a radial plateau at infinity and a tubular layer around each singular hypersurface.
\begin{lemma}\label{ch15:lemma:global-smooth-distance-construction}
Let $\mathcal H$ be a compact closed two-sided smooth hypersurface in $M^n$. For every sufficiently small $\epsilon>0$, the function $\chi_\epsilon$ in \eqref{ch15:equation:singular-cutoff-signed} is smooth and satisfies
\begin{equation}\label{ch15:equation:hypersurface-layer-comparability}
\operatorname{Vol}_g(\mathcal H_{2\epsilon})\le C\epsilon,\qquad
|\nabla_g\chi_\epsilon|_g\le C\epsilon^{-1},
\end{equation}
where $C$ is independent of $\epsilon$.
\end{lemma}
\begin{proof}
The tubular neighborhood theorem yields signed $\delta$-distance $s_{\mathcal H}$ on a fixed compact neighborhood. Since $\theta^{(k)}(0)=0$ for every $k\ge1$, the three branches of $\chi_\epsilon$ match to infinite order at $|s_{\mathcal H}|=\epsilon$ and $|s_{\mathcal H}|=2\epsilon$. Smoothness across $\mathcal H$ follows because $\chi_\epsilon=0$ on $\mathcal H_\epsilon$. The normal exponential map identifies $\mathcal H_{2\epsilon}$ with $\mathcal H\times(-2\epsilon,2\epsilon)$ up to uniformly bounded bilipschitz factors. Continuity and positive-definiteness of $g$ on the compact tube give uniform equivalence of $g$ and $\delta$, which proves the volume and gradient bounds.
\end{proof}
\begin{lemma}\label{ch15:lemma:core-distance-coordinate-radius}
The functions $d_g$ and $\lambda$ in Definition \ref{ch15:defn:exponential-truncation} can be chosen with the following properties: $d_g,\lambda\in C^\infty(M^n)$; $\lambda=0$ on $\{r\le\frac52R_0\}$; $\lambda=1$ on $\{r\ge3R_0\}$; and on $\operatorname{supp}\lambda$:
\begin{equation}\label{ch15:equation:core-distance-exact}
d_g=r-2R_0,\qquad r=d_g+2R_0,\qquad d_g\ge\tfrac12R_0.
\end{equation}
Moreover $|\nabla_gd_g|$ and $|\Delta_gd_g|$ are bounded on $\operatorname{supp}\lambda$, and
\begin{equation*}
\Delta_gd_g=\frac{n-1}{r}+O(r^{-\tau-1})
\end{equation*}
on the asymptotic end.
\end{lemma}
\begin{proof}
Choose any smooth extension of $r-2R_0$ from the exterior region to $M^n$, and choose $\lambda$ as a smooth function of $r$ with the stated plateau values. Since $\lambda=0$ throughout a neighborhood of the arbitrary extension region, only the exterior values enter \eqref{ch15:equation:exponential-truncation-global}. The identities in \eqref{ch15:equation:core-distance-exact} follow directly. The gradient and Laplacian bounds follow from $|\nabla_gr|\le C$, Lemma \ref{ch15:lemma:laplacian-distance-asymptotic}, and compactness of the transition annulus.
\end{proof}
\begin{proposition}\label{ch15:proposition:global-smooth-distance-gradient-bounded}
There is a constant $C>0$ such that
\begin{equation*}
|\nabla_gd_g|\le C\quad\text{on }\operatorname{supp}\lambda,
\qquad |\nabla_g\lambda|\le C,\qquad |\Delta_g\lambda|\le C
\end{equation*}
uniformly on $M^n$.
\end{proposition}
\begin{proof}
The first bound is Lemma \ref{ch15:lemma:core-distance-coordinate-radius}. The other two bounds hold because $\nabla\lambda$ and $\Delta\lambda$ are smooth and supported in a fixed compact annulus.
\end{proof}
\subsection{Properties of Exponential Cutoff Function}
\label{ch15:subsection:truncation-function-properties}
Here we estimate the gradients and integral decay rates of the exponential cutoffs. These bounds will control the cutoff errors on the noncompact end.
\begin{lemma}\label{ch15:lemma:truncation-gradient-integral}
Let $\varphi_\beta$ be as in Definition \ref{ch15:defn:exponential-truncation}. Then $\varphi_\beta$ is smooth and equals $1$ on the fixed inner plateau. Moreover, there is $C>0$ independent of $\beta\ge1$ such that
\begin{equation}\label{ch15:equation:gradient-distance-bound}
|\nabla_gd_g|\le C\quad\text{on }\operatorname{supp}\lambda,
\end{equation}
\begin{equation}\label{ch15:equation:gradient-truncation-bound}
|\nabla_g\varphi_\beta|\le C\beta^{-1/2},
\end{equation}
and
\begin{equation}\label{ch15:equation:truncation-gradient-integral}
\int_{M^n}|\nabla_g\varphi_\beta|^2\,dV_g\le C\beta^{-3/2}.
\end{equation}
In particular, for $\varphi_R=\varphi_{R^3}$:
\begin{equation}\label{ch15:equation:truncation-integral-beta-r3}
\int_{M^n}|\nabla_g\varphi_R|^2\,dV_g\le CR^{-9/2}.
\end{equation}
For $n=3$ the general bound is also $\int_M|\nabla\varphi_\beta|^2\,dV_g\le C\beta^{-n/2}$.
\end{lemma}
\begin{proof}
Differentiating \eqref{ch15:equation:exponential-truncation-global} yields
\begin{equation}\label{ch15:equation:gradient-truncation}
\nabla_g\varphi_\beta
=-2\lambda d_g e^{-\beta d_g^2}\nabla_gd_g
-\beta^{-1}(1-e^{-\beta d_g^2})\nabla_g\lambda .
\end{equation}
The elementary inequality $\sup_{t\ge0}te^{-\beta t^2}=(2e\beta)^{-1/2}$ and Proposition \ref{ch15:proposition:global-smooth-distance-gradient-bounded} prove \eqref{ch15:equation:gradient-truncation-bound}; the cutoff term is only $O(\beta^{-1})$.

Squaring \eqref{ch15:equation:gradient-truncation} and using $(a+b)^2\le2a^2+2b^2$ yield
\begin{equation}\label{ch15:equation:squared-gradient-bound}
|\nabla_g\varphi_\beta|^2
\le C\lambda^2d_g^2e^{-2\beta d_g^2}
+C\beta^{-2}(1-e^{-\beta d_g^2})^2|\nabla_g\lambda|^2 .
\end{equation}
The second term is supported in a fixed compact annulus, and hence its integral is $O(\beta^{-2})$, which is also $O(\beta^{-3/2})$ for $\beta\ge1$. On the support of $\lambda$:
\begin{equation}\label{ch15:equation:distance-two-sided-bound}
d_g=r-2R_0,\qquad r=d_g+2R_0,
\end{equation}
and
\begin{equation}\label{ch15:equation:volume-quant}
dV_g\le Cr^{n-1}\,dr\,d\Omega .
\end{equation} Extending the radial integral to $d_g\ge0$ yields an upper bound
\begin{equation}\label{ch15:equation:integral-reduction-expanded}
\int_M\lambda^2d_g^2e^{-2\beta d_g^2}\,dV_g
\le C\int_0^\infty d^2e^{-2\beta d^2}(d+2R_0)^{n-1}\,dd .
\end{equation}
The substitution $t=\sqrt{2\beta}\,d$ yields
\begin{equation}\label{ch15:equation:integral-substitution}
\int_0^\infty d^2e^{-2\beta d^2}(d+2R_0)^{n-1}\,dd
=(2\beta)^{-3/2}\int_0^\infty t^2e^{-t^2}
\left(2R_0+\frac{t}{\sqrt{2\beta}}\right)^{n-1}\,dt .
\end{equation}
For $\beta\ge1$, the right-hand side is bounded by $C(n,R_0)\beta^{-3/2}$ because all Gaussian moments are finite. Combining this estimate with the compact cutoff contribution proves \eqref{ch15:equation:truncation-gradient-integral}. Setting $\beta=R^3$ proves \eqref{ch15:equation:truncation-integral-beta-r3}.
\end{proof}
\subsection{Laplacian Bounds on the Radial Support}
Second-order control of the radial profile is the remaining ingredient needed to estimate the truncation source.
\begin{lemma}\label{ch15:lemma:laplacian-distance-bounded}
There is $C>0$ such that
\begin{equation}\label{ch15:equation:laplacian-global-bound}
|\Delta_gd_g|\le C\qquad\text{on }\operatorname{supp}\lambda .
\end{equation}
\end{lemma}
\begin{proof}
On $\operatorname{supp}\lambda$, we have $d_g=r-2R_0$ and $r\ge\frac52R_0$. Lemma \ref{ch15:lemma:laplacian-distance-asymptotic} yields
\begin{equation*}
\Delta_gd_g=\Delta_gr=\frac{n-1}{r}+O(r^{-\tau-1}),
\end{equation*}
which is bounded on this fixed exterior region.
\end{proof}
\begin{lemma}\label{ch15:lemma:truncation-smoothness}
For every positive $\beta$, the function $\varphi_\beta$ belongs to $C^\infty(M^n)$.
\end{lemma}
\begin{proof}
Definition \ref{ch15:defn:exponential-truncation} expresses $\varphi_\beta$ as a composition and product of smooth functions. The arbitrary smooth extension of $d_g$ away from the asymptotic end is multiplied by $\lambda$, which vanishes on a neighborhood of that region.
\end{proof}

\begin{lemma}\label{ch15:lemma:elliptic-regularity-manifold}
Let $M^n$ be an asymptotically flat Riemannian manifold in the sense of Definition \ref{ch15:defn:asymptotically-flat-manifold}, and let $u \in H^1_{\mathrm{loc}}(M^n)$ satisfy $\Delta_g u = f$ weakly with $f \in C^\infty(M^n)$. Then $u \in C^\infty(M^n)$, and for any compact subsets $K' \Subset K \subset M^n$, there exists a constant $C(K',K)$ such that
\begin{equation*}
\|u\|_{C^{k,\alpha}(K')} \leq C(K',K) \left( \|u\|_{L^2(K)} + \|f\|_{C^{k-2,\alpha}(K)} \right),
\end{equation*}
where $k \geq 2$ and $\alpha \in (0,1)$, while $K' \Subset K$ means that $K'$ is compactly contained in the interior of $K$.
\end{lemma}
\begin{proof}
Let $x_0\in M^n$, and let $(U,\phi)$ be a coordinate chart about $x_0$. Within this chart, choose concentric coordinate balls $\Omega_j$ with smooth boundaries such that $\Omega_{j+1}\Subset\Omega_j\Subset U$ for every $j\geq0$ and their radii decrease to a positive limit. Consequently, $\Omega_\infty:=\bigcap_{j=0}^\infty\Omega_j$ is a fixed coordinate ball about $x_0$.
In these coordinates, write
\begin{equation*}
\Delta_g u=a^{ij}\partial_i\partial_j u+b^k\partial_k u,
\qquad
a^{ij}=g^{ij},\qquad b^k=-g^{ij}\Gamma_{ij}^k .
\end{equation*}
The coefficients $a^{ij}$ and $b^k$ are smooth on $\overline{\Omega_0}$, and compactness together with positive-definiteness supplies uniform ellipticity there.
The difference-quotient argument for the weak equation on nested coordinate subdomains yields $u\in W^{2,2}_{\mathrm{loc}}(U)$, and hence the equation holds almost everywhere in strong form. Fix a finite $p>\max\{n,2\}$. Interior $W^{2,p}$ regularity for the smooth-coefficient equation yields $u\in W^{2,p}_{\mathrm{loc}}(U)$, and the accompanying interior estimate for strong solutions \cite[Theorem 9.11]{ch11:Gilbarg1983} gives
\begin{equation}\label{ch15:equation:lp-regularity-estimate}
\|u\|_{W^{2,p}(\Omega_2)} \leq C \left( \|u\|_{L^p(\Omega_1)} + \|f\|_{L^p(\Omega_1)} \right),
\end{equation}
where $C$ depends on the fixed nested domains and coefficients but is independent of the particular $u$ and $f$.
Since $\Omega_2$ has a bounded smooth coordinate image, the Sobolev embedding theorem \cite[Theorem 5.4]{ch15:Adams1975} yields
\begin{equation}\label{ch15:equation:sobolev-embedding-holder}
W^{2,p}(\Omega_2) \hookrightarrow C^{1,\alpha}(\overline{\Omega_2}),
\qquad \alpha=1-\frac{n}{p}\in(0,1).
\end{equation}
To iterate this argument, put $L=a^{ij}\partial_i\partial_j+b^\ell\partial_\ell$. Differentiating $Lu=f$, initially in the weak sense, gives
\begin{equation*}
L(\partial_k u)
=\partial_k f-(\partial_k a^{ij})\partial_i\partial_j u
-(\partial_k b^\ell)\partial_\ell u .
\end{equation*}
If $u\in W^{m,p}(\Omega_j)$ for some integer $m\geq2$, the right-hand side belongs to $W^{m-2,p}(\Omega_j)$. Interior regularity therefore yields $\partial_k u\in W^{m,p}(\Omega_{j+1})$ for every $k$, and hence $u\in W^{m+1,p}(\Omega_{j+1})$. Starting with $m=2$ and $j=2$, induction gives
\begin{equation*}
u\in W^{m,p}(\Omega_m)\qquad\text{for every integer }m\geq2.
\end{equation*}
It follows that $u\in W^{m,p}(\Omega_\infty)$ for every $m\geq2$. The Sobolev embedding theorem on the fixed bounded smooth domain $\Omega_\infty$ then yields $u\in C^\infty(\Omega_\infty)$. Since $x_0$ is arbitrary, $u\in C^\infty(M^n)$.
For $K'\Subset K$, choose a finite cover of $K'$ by coordinate balls $B$ equipped with concentric balls $B''$ and $B'$ such that $B\Subset B''\Subset B'$ and $\overline{B'}\subset\operatorname{int}K$. In such a coordinate ball, the equation has the divergence form
\begin{equation*}
\partial_i(a^{ij}\partial_j u)+(b^j-\partial_i a^{ij})\partial_j u=f .
\end{equation*}
For any fixed $q>n/2$, the local supremum estimate for divergence-form weak solutions \cite{ch11:Gilbarg1983} gives
\begin{equation*}
\|u\|_{L^\infty(B'')} \leq C \left( \|u\|_{L^2(B')} + \|f\|_{L^q(B')} \right).
\end{equation*}
The interior Schauder estimates for uniformly elliptic operators with smooth coefficients \cite{ch11:Gilbarg1983}, applied on $B\Subset B''$ and summed over the finite cover, therefore give
\begin{equation*}
\|u\|_{C^{k,\alpha}(K')} \leq C(K',K) \left( \|u\|_{L^2(K)} + \|f\|_{C^{k-2,\alpha}(K)} \right)
\end{equation*}
for every integer $k\geq2$ and every $\alpha\in(0,1)$. The constant may also depend on the fixed $k$, $\alpha$, $q$, and metric coefficients.
\end{proof}
\subsection{Integral Estimates for Double-Layer Cutoff}
\label{ch15:subsection:double-layer-truncation}
For a compact closed hypersurface across which the metric need not admit a $C^2$ extension, we derive the integral estimates for our double-layer cutoff.
\begin{lemma}\label{ch15:lemma:double-layer-truncation-integral}
Let $\mathcal H$ be a compact closed two-sided singular hypersurface, and define the double-layer cutoff function:
\begin{equation*}
\psi_{\epsilon,R}(p) = \varphi_R(p) \cdot \chi_\epsilon(p),
\end{equation*}
where $\chi_\epsilon$ is the singularity-cutoff component from Definition \ref{ch15:defn:double-layer-exponential-truncation} (its transition layer is $\mathcal H_{2\epsilon}\setminus\overline{\mathcal H_\epsilon}$, whose volume is $O(\epsilon)$ by Lemma \ref{ch15:lemma:global-smooth-distance-construction}), and $\varphi_R$ is the exponential cutoff function with $\beta=R^3$. Then:
\begin{equation}\label{ch15:equation:double-layer-gradient-integral}
\int_{M^n} |\nabla_g \psi_{\epsilon,R}|^2 dV_g \leq C \left(R^{-\frac{9}{2}} + \epsilon^{-1}\right),
\end{equation}
where $C > 0$ is a constant independent of $\epsilon$ and $R$.
\end{lemma}
\begin{proof}
By the product rule for covariant derivatives, expand the gradient of $\psi_{\epsilon,R}$ as:
\begin{equation*}
\nabla_g \psi_{\epsilon,R} = \nabla_g \varphi_R \cdot \chi_\epsilon + \varphi_R \cdot \nabla_g \chi_\epsilon.
\end{equation*}
By the triangle inequality for $L^2$ norms:
\begin{equation}\label{ch15:equation:l2-triangle}
\left\| \nabla_g \psi_{\epsilon,R} \right\|_{L^2}^2 \leq 2 \left( \left\| \nabla_g \varphi_R \cdot \chi_\epsilon \right\|_{L^2}^2 + \left\| \varphi_R \cdot \nabla_g \chi_\epsilon \right\|_{L^2}^2 \right).
\end{equation}

\medskip
We first estimate the first term.

\noindent The function $\chi_\epsilon$ satisfies $0 \leq \chi_\epsilon \leq 1$ by Definition \ref{ch15:defn:double-layer-exponential-truncation}. Therefore, we obtain
\begin{equation*}
\left\| \nabla_g \varphi_R \cdot \chi_\epsilon \right\|_{L^2}^2 \leq \left\| \nabla_g \varphi_R \right\|_{L^2}^2.
\end{equation*}
By Lemma \ref{ch15:lemma:truncation-gradient-integral} and \eqref{ch15:equation:truncation-integral-beta-r3}, the integral of $|\nabla_g \varphi_R|^2$ decays as $R^{-\frac{9}{2}}$. Hence, we obtain
\begin{equation}\label{ch15:equation:term1-bound-2}
\left\| \nabla_g \varphi_R \cdot \chi_\epsilon \right\|_{L^2}^2 \leq C R^{-\frac{9}{2}}.
\end{equation}

\medskip
Next, we estimate the second term.

\noindent The function $\varphi_R$ satisfies $0 \leq \varphi_R \leq 1$ by Definition \ref{ch15:defn:exponential-truncation}. Therefore, we obtain
\begin{equation*}
\left\| \varphi_R \cdot \nabla_g \chi_\epsilon \right\|_{L^2}^2 \leq \left\| \nabla_g \chi_\epsilon \right\|_{L^2}^2.
\end{equation*}
On the transition layer, Definition \ref{ch15:defn:double-layer-exponential-truncation} yields
\begin{equation}\label{ch15:equation:chi-gradient-unified}
\nabla_g\chi_\epsilon
=\theta'\!\left(\frac{|s_{\mathcal H}|-\epsilon}{\epsilon}\right)\frac{\operatorname{sgn}(s_{\mathcal H})}{\epsilon}\nabla_gs_{\mathcal H},
\qquad |\nabla_g\chi_\epsilon|\le\frac{C}{\epsilon},
\end{equation}
where the last bound uses uniform equivalence of $g$ and $\delta$ on the compact tube. Moreover, the gradient $\nabla_g\chi_\epsilon$ is supported in the layer $\mathcal{H}_{2\epsilon}\setminus\mathcal{H}_\epsilon$. Since $\mathcal{H}$ is a compact $(n-1)$-dimensional hypersurface, the tubular neighborhood volume satisfies $\operatorname{Vol}(N_{4\epsilon}(\mathcal{H})) = \mathcal{O}(\epsilon)$, and Lemma \ref{ch15:lemma:global-smooth-distance-construction} yields
\begin{equation}\label{ch15:equation:tube-volume}
\operatorname{Vol}\bigl(\mathcal{H}_{2\epsilon}\bigr) = \mathcal{O}(\epsilon).
\end{equation}
Combining \eqref{ch15:equation:chi-gradient-unified} and \eqref{ch15:equation:tube-volume} yields
\begin{equation}\label{ch15:equation:term2-raw}
\left\| \nabla_g \chi_\epsilon \right\|_{L^2}^2
= \int_{\mathcal{H}_{2\epsilon}\setminus\mathcal{H}_\epsilon} |\nabla_g \chi_\epsilon|^2\, dV_g
\leq \frac{C^2}{\epsilon^2}\cdot\mathcal{O}(\epsilon) = \mathcal{O}(\epsilon^{-1}).
\end{equation}

\medskip
Finally, we combine these bounds to estimate the full integral.

\noindent Substitute \eqref{ch15:equation:term1-bound-2} and \eqref{ch15:equation:term2-raw} into \eqref{ch15:equation:l2-triangle}:
\begin{equation*}
\left\| \nabla_g \psi_{\epsilon,R} \right\|_{L^2}^2 \leq 2 \left( C R^{-\frac{9}{2}} + C \epsilon^{-1} \right) = C' \left( R^{-\frac{9}{2}} + \epsilon^{-1} \right),
\end{equation*}
where $C' = 2C$ is independent of $\epsilon$ and $R$, which proves \eqref{ch15:equation:double-layer-gradient-integral}.
\end{proof}
\begin{remark}\label{ch15:remark:singularity-term-decay-clarification}
The singularity term in Lemma \ref{ch15:lemma:double-layer-truncation-integral} obeys $\int_{M^n} |\nabla_g \chi_\epsilon|^2 dV_g = \mathcal{O}(\epsilon^{-1})$, because $|\nabla_g\chi_\epsilon|\leq C/\epsilon$ on a hypersurface layer of volume $\mathcal{O}(\epsilon)$. The Bochner argument separately controls the singular-layer flux and the weak Ricci or scalar curvature remainder.
\end{remark}
\begin{proposition}\label{ch15:proposition:multiple-singularity-global-distance}
Let $\mathcal H_1,\dots,\mathcal H_k$ be mutually disjoint compact closed two-sided smooth hypersurfaces in $M^n$. There are $\epsilon_0>0$ and smooth functions $\chi_{\epsilon,i}$, for $0<\epsilon<\epsilon_0$, such that their transition layers are pairwise disjoint and
\begin{equation*}
\operatorname{Vol}_g((\mathcal H_i)_{2\epsilon})\le C\epsilon,
\qquad |\nabla_g\chi_{\epsilon,i}|\le C\epsilon^{-1},
\qquad 0\le\chi_{\epsilon,i}\le1 .
\end{equation*}
The product
\begin{equation*}
\Psi_{\epsilon,R}=\varphi_R\prod_{i=1}^k\chi_{\epsilon,i}
\end{equation*}
is smooth, vanishes on a neighborhood of each $\mathcal H_i$, and equals $\varphi_R$ outside the union of the layers $(\mathcal H_i)_{2\epsilon}$.
\end{proposition}
\begin{proof}
Compactness and disjointness give
\begin{equation*}
d_0:=\min_{i\ne j}\operatorname{dist}_g(\mathcal H_i,\mathcal H_j)>0.
\end{equation*}
Indeed, a sequence realizing distance zero would have convergent subsequences with a common limit point, contradicting disjointness. Choose tubular neighborhoods $U_i$ of $\mathcal H_i$ with pairwise disjoint closures. On each $U_i$, let $s_i$ be signed distance with respect to the smooth background metric, and define $\chi_{\epsilon,i}$ by \eqref{ch15:equation:singular-cutoff-signed} with $s_i$ in place of $s_{\mathcal H}$. Lemma \ref{ch15:lemma:global-smooth-distance-construction} yields the stated smoothness, volume, and gradient estimates. Disjointness of the layers makes the product smooth and ensures that only one singular cutoff is nonconstant near each $\mathcal H_i$. The outer factor $\varphi_R$ is smooth and equals $1$ on a fixed neighborhood of all singular layers after the compact core is enlarged.
\end{proof}
\begin{remark}\label{ch15:remark:multiple-singularity-distance-usage}
For $\Psi_{\epsilon,R}=\varphi_R\prod_i\chi_{\epsilon,i}$, the product rule yields
\begin{equation*}
|\nabla\Psi_{\epsilon,R}|^2
\le C|\nabla\varphi_R|^2+C\sum_i|\nabla\chi_{\epsilon,i}|^2
\end{equation*}
because the singular transition layers are disjoint. Consequently, Lemma \ref{ch15:lemma:double-layer-truncation-integral} applies to each component, with constants depending only on the finite number and geometry of the hypersurfaces.
\end{remark}
\subsection{A Covering-Map Criterion for Local Diffeomorphisms}
\label{ch15:section:covering-map-criterion}
A covering-map criterion will be used in our rigidity argument. We recall that a local diffeomorphism $\Phi:M^n\to N^n$ between connected smooth Riemannian manifolds is a \textbf{covering map} whenever the pullback metric $\Phi^*g_N$ on $M^n$ is complete.
\subsubsection{Basic Definitions}
Let $(M^n, g_M)$ and $(N^n, g_N)$ be $n$-dimensional connected smooth Riemannian manifolds, and let $\Phi: M^n \to N^n$ denote a smooth map between them.
\begin{definition}\label{ch15:defn:local-diffeomorphism}
A smooth map $\Phi$ is called a \textbf{local diffeomorphism} if for every point $p\in M^n$, there exist open neighborhoods $U_p \subset M^n$ and $V_{\Phi(p)} \subset N^n$ such that the restricted map $\Phi\big|_{U_p}: U_p \to V_{\Phi(p)}$ is a smooth diffeomorphism. A smooth map is a local diffeomorphism if and only if its tangent map $D\Phi_p: T_pM^n \to T_{\Phi(p)}N^n$ is a linear isomorphism at every point $p\in M^n$, which is equivalent to
\begin{equation*}
\det(D\Phi_p) \neq 0, \quad \forall\, p\in M^n.
\end{equation*}
\end{definition}
\begin{definition}\label{ch15:defn:complete-manifold}
A Riemannian manifold $(M^n, g_M)$ is \textbf{complete} if every geodesic defined on a finite open interval can be extended infinitely in both directions. By the Hopf-Rinow theorem, completeness of a connected Riemannian manifold is equivalent to the convergence of all Cauchy sequences with respect to the Riemannian distance $d_M$.
\end{definition}
\begin{definition}\label{ch15:defn:bounded-tangent-map}
For each point $p\in M^n$, the tangent map $D\Phi_p: T_pM^n \to T_{\Phi(p)}N^n$ is a linear operator. The operator norm of $D\Phi_p$ is defined as
\begin{equation}
\label{ch15:equation:operator-norm}
\|D\Phi_p\| = \sup\left\{ \frac{|D\Phi_p(v)|_{g_N}}{|v|_{g_M}} \,\bigg|\, v\in T_pM^n,\ v\neq 0 \right\}.
\end{equation}
The tangent map $D\Phi$ is \textbf{globally uniformly bounded} if there exists a positive constant $C$ such that
\begin{equation}
\label{ch15:equation:uniform-bound}
\sup_{p\in M^n} \|D\Phi_p\| \leq C.
\end{equation}
\end{definition}
\begin{definition}\label{ch15:defn:covering-map}
Let $X$ and $Y$ be connected topological spaces. A continuous surjective map $\pi: X \to Y$ is a \textbf{covering map} if every point $y\in Y$ has an open neighborhood $V\subset Y$ of $y$ such that
\begin{equation*}
\pi^{-1}(V) = \bigcup_{\alpha\in \Lambda} U_\alpha,
\end{equation*}
where $\{U_\alpha\}_{\alpha\in\Lambda}$ is a family of pairwise disjoint open subsets of $X$, and each restricted map $\pi\big|_{U_\alpha}: U_\alpha \to V$ is a homeomorphism. Such a $V$ is called a fundamental neighborhood of $y$.
\end{definition}
\subsubsection{Lipschitz Continuity Induced by Bounded Tangent Map}
A uniform tangent bound converts curve-length comparison into a global distance estimate.
\begin{lemma}\label{ch15:lemma:lipschitz-map}
If the smooth map $\Phi:M^n\to N^n$ has a globally uniformly bounded tangent map satisfying \eqref{ch15:equation:uniform-bound}, then $\Phi$ is a $C$-Lipschitz map with respect to Riemannian distances $d_M$ and $d_N$. The Lipschitz inequality reads
\begin{equation}
\label{ch15:equation:lipschitz-ineq}
d_N\big(\Phi(p), \Phi(q)\big) \leq C\cdot d_M(p,q), \quad \forall\, p,q\in M^n.
\end{equation}
\end{lemma}
\begin{proof}
Let $p,q\in M^n$; no completeness of $M^n$ is needed. By the definition of the Riemannian distance as the infimum of lengths of connecting curves, for every $\delta>0$ there exists a piecewise smooth curve $\gamma: [0,1] \to M^n$ with endpoints $\gamma(0)=p$ and $\gamma(1)=q$. Its length satisfies
\begin{equation*}
L(\gamma) = \int_0^1 |\gamma'(t)|_{g_M} dt \leq d_M(p,q)+\delta.
\end{equation*}
Construct the composite curve $\sigma = \Phi\circ\gamma: [0,1]\to N^n$. The chain rule for tangent maps yields
\begin{equation*}
\sigma'(t) = D\Phi_{\gamma(t)}\big(\gamma'(t)\big).
\end{equation*}
Combining the operator norm definition \eqref{ch15:equation:operator-norm} with the uniform bound \eqref{ch15:equation:uniform-bound} yields the pointwise estimate
\begin{equation*}
|\sigma'(t)|_{g_N} \leq \|D\Phi_{\gamma(t)}\| \cdot |\gamma'(t)|_{g_M} \leq C \cdot |\gamma'(t)|_{g_M}.
\end{equation*}
Integrating the norm of $\sigma'(t)$ over $[0,1]$ yields the length of $\sigma$:
\begin{equation*}
L(\sigma) = \int_0^1 |\sigma'(t)|_{g_N} dt \leq C \int_0^1 |\gamma'(t)|_{g_M} dt \leq C\cdot\big(d_M(p,q)+\delta\big).
\end{equation*}
The Riemannian distance $d_N(\Phi(p),\Phi(q))$ is the infimum of lengths of all curves connecting $\Phi(p)$ and $\Phi(q)$. Consequently, the distance satisfies
\begin{equation*}
d_N\big(\Phi(p), \Phi(q)\big) \leq L(\sigma) \leq C\cdot\big(d_M(p,q)+\delta\big),
\end{equation*}
and letting $\delta\to0$ verifies inequality \eqref{ch15:equation:lipschitz-ineq}.
\end{proof}
\begin{remark}\label{ch15:remark:lipschitz-corollary}
A Lipschitz map is continuous, sends bounded subsets of $M^n$ to bounded subsets of $N^n$, and maps Cauchy sequences to Cauchy sequences. When $C=1$, it does not increase distances. These properties follow from the uniform tangent bound.
\end{remark}
\subsubsection{Main Theorem: Local Diffeomorphism with Complete Pullback Metric Yields Covering Map}
Completeness of the pullback metric upgrades a local diffeomorphism to a covering, providing the topological step used in Euclidean rigidity.
\begin{theorem}\label{ch15:theorem:covering-map-criterion}
Let $M^n$ and $N^n$ be connected smooth Riemannian manifolds. Let $\Phi:M^n\to N^n$ be a smooth map. If $\Phi$ is a local diffeomorphism and the pullback metric $\Phi^*g_N$ on $M^n$ is complete, then $\Phi:M^n\to N^n$ is a covering map.
\end{theorem}
\begin{proof}
The assertion is the complete-pullback case of the differentiable covering theorem of Wolf and Griffiths; see \cite[Theorem 1 and Corollary 2]{ch15:WolfGriffiths1963}.
\end{proof}
\begin{remark}\label{ch15:remark:covering-equivalent-forms}
The complete-pullback formulation of the covering theorem is used here.
Since $\Phi$ is a local diffeomorphism, the pullback $\Phi^*g_N$ is a genuine Riemannian metric on $M^n$. If $(M^n,g_M)$ is complete and the inverse tangent map is uniformly bounded with $\|(D\Phi_p)^{-1}\|\leq C'$ for every $p\in M^n$, then $\Phi^*g_N\geq(C')^{-2}g_M$, hence $\Phi^*g_N$ is complete and Theorem \ref{ch15:theorem:covering-map-criterion} applies. A uniform upper bound on $\|D\Phi\|$ alone does not suffice: the map $\Phi=\arctan:\mathbb{R}\to\mathbb{R}$ is a local diffeomorphism with $\|D\Phi\|\leq1$ on the complete real line, yet it is not surjective and hence not a covering map.
\end{remark}

\section{Nonnegativity of ADM Mass}
\label{ch15:section:nonnegativity-proof}
The Bochner formula now relates the ADM mass to boundary integrals of harmonic-function gradients. Our argument uses the truncations and harmonic sequences from Section \ref{ch15:section:technical-lemmas}; the curvature sign convention $\operatorname{Ric}_{jk}=R^{i}{}_{jik}$ of Subsection \ref{ch15:subsection:notation-convention} (vii) remains in force.

\subsection{The Bochner Identity and Mass Variation}\label{ch15:subsection:fundamental-bochner-identity-mass-variation}
The Bochner formula is our starting point. From it we derive the correspondence between the ADM mass and boundary integrals of harmonic-function gradients.
\begin{lemma}\label{ch15:lemma:bochner-formula}
Let $(M^n, g)$ be an $n$-dimensional Riemannian manifold, and let $u \in C^\infty(M^n)$ be a smooth function. Then:
\begin{equation}\label{ch15:equation:display-formula-1739}
\begin{aligned}
\frac{1}{2} \Delta_g |\nabla_g u|^2 = {}& |\nabla_g^2 u|^2 + \text{Ric}_g(\nabla_g u, \nabla_g u) \\
&+ \langle \nabla_g u, \nabla_g (\Delta_g u) \rangle,
\end{aligned}
\end{equation}
where $\nabla_g^2 u = \nabla_i \nabla_j u$ is the Hessian tensor, with the norm
\begin{equation*}
|\nabla_g^2 u|^2 = g^{ik}g^{jl} \nabla_i \nabla_j u \cdot \nabla_k \nabla_l u,
\end{equation*}
and $\text{Ric}_g(\nabla_g u, \nabla_g u) = g^{ik}g^{jl} \text{Ric}_{ij} \nabla_k u \cdot \nabla_l u$ denotes the Ricci quadratic form evaluated on $\nabla_g u$, where $\text{Ric}_{ij}$ denotes the Ricci tensor components.
\end{lemma}
\begin{proof}
Fix $p\in M^n$ and choose a local orthonormal frame $\{e_i\}_{i=1}^n$ that is normal at $p$. At $p$, the product and metric-compatibility rules give
\begin{equation}\label{ch15:equation:bochner-gradient-expansion}
\frac{1}{2}\Delta_g |\nabla_g u|^2
= \sum_{i,j=1}^n (\nabla_i\nabla_j u)^2
+ \sum_{j=1}^n \nabla_j u\, \nabla_i\nabla_i\nabla_j u.
\end{equation}
For each fixed $j$, torsion-freeness first yields $\nabla_i\nabla_j u=\nabla_j\nabla_i u$. Applying the Ricci identity to the vector $\nabla_i u$ and summing over $i$ yields
\begin{equation}\label{ch15:equation:bochner-ricci-identity}
\sum_{i=1}^n\nabla_i\nabla_i\nabla_j u
= \sum_{i=1}^n\nabla_j\nabla_i\nabla_i u
+ \sum_{i=1}^n\left\langle R(e_i,e_j)\nabla_g u,e_i\right\rangle_g,
\end{equation}
where we use the convention $\operatorname{Ric}_{jk}=R^{i}{}_{jik}$:
\begin{equation*}
\sum_{i=1}^n\left\langle R(e_i,e_j)\nabla_g u,e_i\right\rangle_g
=\operatorname{Ric}_g(e_j,\nabla_g u).
\end{equation*}
Multiplying \eqref{ch15:equation:bochner-ricci-identity} by $\nabla_j u$ and summing over $j$ yields
\begin{equation}\label{ch15:equation:bochner-curvature-term}
\sum_{j=1}^n\nabla_j u\, \nabla_i\nabla_i\nabla_j u
= \left\langle \nabla_g u,\nabla_g(\Delta_g u)\right\rangle_g
+ \operatorname{Ric}_g(\nabla_g u,\nabla_g u).
\end{equation}
Substitution of \eqref{ch15:equation:bochner-curvature-term} into \eqref{ch15:equation:bochner-gradient-expansion} proves \eqref{ch15:equation:display-formula-1739} at $p$. Since $p$ is arbitrary, the identity holds on $M^n$.
\end{proof}
\begin{lemma}\label{ch15:lemma:weight-sobolev-embed}
Let $(M^n,g)$ be asymptotically flat and let $\{v_j\}\subset H^1_{-\delta}(M^n)$ be bounded. Suppose that, on the exterior domain $E=M^n\setminus\overline{B_{R_0}}$, each $v_j$ solves $\Delta_gv_j=f_j$, where $\{f_j\}$ is bounded in $C^{k,\alpha}(K)$ for every compact $K\subset E$ and every fixed $k$ used below. Then a subsequence converges in $C^{2,\alpha}_{\mathrm{loc}}(E)$. If the original sequence also converges weakly in $H^1_{-\delta}$, the local limit equals that weak limit.
\end{lemma}
\begin{proof}
On each compact coordinate patch $U\Subset E$, the weight $\sigma$ is bounded above and below by positive constants depending on $U$. Hence the sequence is bounded in $W^{1,2}(U)$ and has a subsequence converging strongly in $L^2(U)$ by the Rellich--Kondrachov theorem. The uniform ellipticity of $g$ and the interior Schauder estimate give, for $U'\Subset U$:
\begin{equation*}
\|v_j\|_{C^{k+2,\alpha}(U')}
\le C(U',U)\bigl(\|v_j\|_{L^2(U)}+\|f_j\|_{C^{k,\alpha}(U)}\bigr).
\end{equation*}
We apply this estimate with $k=1$, obtaining a uniform $C^{3,\alpha}$ bound on a slightly smaller subdomain. The compact embedding from $C^{3,\alpha}$ into $C^{2,\alpha}$ on that subdomain, together with the Arzel\`a--Ascoli theorem, yields a subsequence converging in $C^{2,\alpha}$. A diagonal argument over a countable compact exhaustion of $E$ yields $C^{2,\alpha}_{\mathrm{loc}}$ convergence. The limit is uniquely determined on each patch by the strong local $L^2$ limit, and hence coincides with the weak $H^1_{-\delta}$ limit whenever the latter exists. For a correction family $f_j=-a_{R_j}^{-1}\Delta_g(x_i\varphi_{R_j})$, the uniform bound $0<a_{R_j}^{-1}\leq2$ for $R_j\geq2$, uniform local derivative bounds, and smoothness of $x_i$ imply the required hypotheses.
\end{proof}
 \subsection{Construction of Modified Harmonic Function Sequences}
\label{ch15:subsection:modified-harmonic-sequence}
The next construction produces modified harmonic functions and the energy estimates on which the subsequent convergence argument rests.
\begin{proposition}\label{ch15:proposition:modified-harmonic-existence}
Let $(M^n, g)$ be an $n$-dimensional asymptotically flat manifold in the sense of Definition \ref{ch15:defn:asymptotically-flat-manifold}; the decay exponent therefore lies in the full Bartnik range $\tau > \frac{n-2}{2}$. The construction distinguishes two cases according to the position of $\tau$ relative to $1$.

\medskip
For $\tau>1$, we use the weighted isomorphism. Fix any weight parameter $\delta$ satisfying
\begin{equation}\label{ch15:equation:weight-delta-def}
\delta\in\left(\max\left\{2-\frac{n}{2},\ \frac{n+2}{2}-\tau\right\},\ \frac{n}{2}\right).
\end{equation}
Let $\varphi_R$ denote the exponential cutoff with $\beta = R^3$. For $R>1$, put $a_R=1-R^{-3}$. For each $i \in \{1,\dots,n\}$, there exists $v_{i,R} \in H^1_{-\delta}(M^n)$ such that
\begin{equation*}
u_{i,R} = a_R^{-1}x_i \varphi_R + v_{i,R}
\end{equation*}
satisfies $\Delta_g u_{i,R} = 0$. Moreover, there exists a constant $C = C(n,g,\tau,\delta) > 0$, independent of $R$ for $R\geq2$, such that the uniform energy estimate
\begin{equation*}
\|v_{i,R}\|_{H^1_{-\delta}(M^n)} \leq C
\end{equation*}
holds.

\medskip
For $\frac{n-2}{2}<\tau\le1$, we use the nonexceptional weighted construction. This case occurs only for $n=3$. For every $\tau'\in(\frac{n-2}{2},\tau)$ and each $i\in\{1,\dots,n\}$, there exists $u_i\in C^\infty(M^n)$ such that $\Delta_gu_i=0$ and
\begin{equation}\label{ch15:equation:harmonic-decomp-barrier}
u_i=x_i+w_i,\qquad
w_i=O(r^{1-\tau'}),\qquad
\nabla_gw_i=O(r^{-\tau'}),\qquad
\nabla_g^2w_i=O(r^{-\tau'-1}).
\end{equation}
At the endpoint $\tau=1$, this says that for every $\epsilon\in(0,1-\frac{n-2}{2})$:
\begin{equation}\label{ch15:equation:harmonic-decomp-barrier-endpoint}
u_i=x_i+w_i,\qquad w_i=O(r^\epsilon),\qquad
\nabla_gw_i=O(r^{-1+\epsilon}),\qquad
\nabla_g^2w_i=O(r^{-2+\epsilon}).
\end{equation}
\end{proposition}
\begin{lemma}\label{ch15:lemma:term1-core-integral-estimate}
Let $(M^n, g)$ be an $n$-dimensional asymptotically flat manifold with $n\geq3$ as in Definition \ref{ch15:defn:asymptotically-flat-manifold}. Let $\varphi_R$ be as in Definition \ref{ch15:defn:exponential-truncation}, and let $\delta$ be the weight of Case 1 ($\tau>1$) in Proposition \ref{ch15:proposition:modified-harmonic-existence}. The weighted integral estimate
\begin{equation}\label{ch15:equation:term1-integral-estimate}
\|\varphi_R \Delta_g x_i\|_{L^2_{-\delta+2}}^2
\leq C \int_{R_0}^{\infty} r^{\,n+1-2\delta-2\tau} dr < \infty
\end{equation}
holds for some uniform constant $C>0$ independent of $R$.
\end{lemma}
\begin{proof}
From Definition \ref{ch15:defn:weighted-sobolev-space}, the squared norm of the weighted $L^2_{-\delta+2}$ space has the integral representation
\begin{equation}\label{ch15:equation:term1-norm-def}
\|\varphi_R \Delta_g x_i\|_{L^2_{-\delta+2}}^2
= \int_{M^n} |\varphi_R \Delta_g x_i|^2 \sigma^{-2\delta+4} dV_g.
\end{equation}
The smooth positive functions $\sigma$ and $r$ are uniformly comparable on the compact core, and $\sigma\sim r$ on the end. Hence $\sigma^{-2\delta+4}$ can be estimated by $r^{-2\delta+4}$ up to a fixed constant in the estimates below. The exponential cutoff function satisfies the global pointwise bound
\begin{equation}\label{ch15:equation:truncation-bound}
0\leq \varphi_R(p)\leq 1,\quad \forall p\in M^n
\end{equation}
as stated in Definition \ref{ch15:defn:exponential-truncation}. Furthermore, the Laplacian of the Euclidean coordinate function admits the asymptotic expansion
\begin{equation*}
\Delta_g x_i = \mathcal{O}(r^{-\tau-1}).
\end{equation*}
Since $\partial_j\partial_k x_i=0$, the Laplace--Beltrami operator yields $\Delta_g x_i = -g^{jk}\Gamma^i_{jk} = \mathcal{O}(r^{-\tau-1})$, hence there exists $C_0>0$ such that
\begin{equation}\label{ch15:equation:laplacian-bound}
|\Delta_g x_i|\leq C_0 r^{-\tau-1}
\end{equation}
on the exterior region; on the compact core the bound is immediate. Combining \eqref{ch15:equation:truncation-bound} and \eqref{ch15:equation:laplacian-bound}, we obtain the pointwise inequality
\begin{equation}\label{ch15:equation:pointwise-bound-term1}
|\varphi_R \Delta_g x_i|^2 r^{-2\delta+4} \leq C_0^2 \, r^{-2\tau-2} r^{-2\delta+4} = C_0^2 \, r^{-2\delta-2\tau+2}.
\end{equation}
Substitute \eqref{ch15:equation:pointwise-bound-term1} into \eqref{ch15:equation:term1-norm-def} to derive
\begin{equation*}
\|\varphi_R \Delta_g x_i\|_{L^2_{-\delta+2}}^2
\leq C_0^2 \int_{M^n} r^{-2\delta-2\tau+2} dV_g.
\end{equation*}
On the exterior region we use the standard spherical decomposition of the volume element. The Riemannian volume element satisfies
\begin{equation}\label{ch15:equation:volume-element-term1}
dV_g = r^{n-1} \big(1+\mathcal{O}(r^{-\tau})\big) dr\,d\omega,
\end{equation}
where $d\omega$ denotes the volume element of the $(n-1)$-dimensional unit sphere. We decompose the manifold integral into a compact inner domain and an exterior asymptotic domain:
\begin{equation*}
\int_{M^n} r^{-2\delta-2\tau+2} dV_g = \int_{\{r<R_0\}} r^{-2\delta-2\tau+2} dV_g + \int_{\{r\geq R_0\}} r^{-2\delta-2\tau+2} dV_g.
\end{equation*}
Since $\{r<R_0\}$ is a compact set, there exists a constant $C_1>0$ such that
\begin{equation}\label{ch15:equation:compact-integral-bound-term1}
\int_{\{r<R_0\}} r^{-2\delta-2\tau+2} dV_g \leq C_1.
\end{equation}
Substitute \eqref{ch15:equation:volume-element-term1} into the exterior integral:
\begin{equation}\label{ch15:equation:exterior-integral-bound-term1}
\int_{\{r\geq R_0\}} r^{-2\delta-2\tau+2} dV_g \leq C_2 \int_{R_0}^{\infty} r^{-2\delta-2\tau+2} \cdot r^{n-1} dr.
\end{equation}
Combining \eqref{ch15:equation:compact-integral-bound-term1} and \eqref{ch15:equation:exterior-integral-bound-term1}, we have
\begin{equation}\label{ch15:equation:integral-reduction-term1}
\int_{M^n} r^{-2\delta-2\tau+2} dV_g
\leq C_0^2\left(C_1 + C_2 \int_{R_0}^{\infty} r^{-2\delta-2\tau+2} \cdot r^{n-1} dr\right).
\end{equation}
Combining the powers of $r$ yields
\begin{equation}\label{ch15:equation:exponent-combine-term1}
r^{-2\delta-2\tau+2} \cdot r^{n-1} = r^{\,n+1-2\delta-2\tau}.
\end{equation}
We verify integral convergence: the exponent satisfies
\begin{equation*}
n+1-2\delta-2\tau < -1 \iff \tau > \frac{n+2}{2}-\delta,
\end{equation*}
and the last inequality is exactly the constraint $\delta>\frac{n+2}{2}-\tau$ imposed in the choice of $\delta$ in Proposition \ref{ch15:proposition:modified-harmonic-existence}. Hence the controlling radial integral $\int_{R_0}^{\infty} r^{\,n+1-2\delta-2\tau} dr$ converges to a finite constant independent of $R$. Substituting \eqref{ch15:equation:integral-reduction-term1} and \eqref{ch15:equation:exponent-combine-term1} into \eqref{ch15:equation:term1-integral-estimate} completes the proof.
\end{proof}
\begin{lemma}\label{ch15:lemma:laplacian-exponential-truncation}
For every $R\ge1$, we define
\begin{equation}\label{ch15:equation:truncation-def}
\eta_R=e^{-R^3d_g^2},\qquad
\varphi_R=1-\lambda R^{-3}(1-\eta_R).
\end{equation}
Then
\begin{equation}\label{ch15:equation:laplacian-truncation-estimate}
|\Delta_g\eta_R|\le C(R^6d_g^2+R^3)e^{-R^3d_g^2}
\end{equation}
on $\operatorname{supp}\lambda$, and
\begin{equation}\label{ch15:equation:laplacian_phi_r_bound}
|\Delta_g\varphi_R|
\le C(R^3d_g^2+1)e^{-R^3d_g^2}
+CR^{-3}\mathbf 1_A,
\end{equation}
where $A$ is the fixed compact annulus supporting the derivatives of $\lambda$.
\end{lemma}
\begin{proof}
On $\operatorname{supp}\lambda$:
\begin{equation}\label{ch15:equation:gradient-truncation-2}
\nabla_g\eta_R=-2R^3d_ge^{-R^3d_g^2}\nabla_gd_g,
\end{equation}
and
\begin{equation*}
\Delta_g\eta_R=(4R^6d_g^2-2R^3)e^{-R^3d_g^2}|\nabla_gd_g|^2
-2R^3d_ge^{-R^3d_g^2}\Delta_gd_g .
\end{equation*}
Lemma \ref{ch15:lemma:laplacian-distance-bounded} and Proposition \ref{ch15:proposition:global-smooth-distance-gradient-bounded} prove \eqref{ch15:equation:laplacian-truncation-estimate}. Moreover, we have
\begin{equation}\label{ch15:equation:laplacian-chain-rule}
\Delta_g\varphi_R
=R^{-3}(\eta_R-1)\Delta_g\lambda
+2R^{-3}\langle\nabla_g\lambda,\nabla_g\eta_R\rangle
+R^{-3}\lambda\Delta_g\eta_R .
\end{equation}
All terms containing derivatives of $\lambda$ are supported in $A$. The first is $O(R^{-3})$. On $A$ we have $d_g\geq R_0/2$, and hence $e^{-R^3d_g^2}\leq e^{-cR^3}$. Consequently, the second term is $O(R^{-N})$ for every fixed $N>0$, despite the algebraic cancellation of the factors $R^3$ and $R^{-3}$. In particular, both terms are included in $CR^{-3}\mathbf 1_A$. The remaining term yields the Gaussian part of \eqref{ch15:equation:laplacian_phi_r_bound}.
\end{proof}

\begin{proof}
We prove Proposition \ref{ch15:proposition:modified-harmonic-existence} in two regimes. Our argument uses weighted Sobolev solvability in Case 1 and weighted Fredholm solvability, together with Morrey and Schauder estimates at a nonexceptional growth weight, in Case 2.

\medskip
Suppose first that $\tau>1$.

\noindent We first verify the solvability hypotheses of Lemma \ref{ch15:lemma:weighted-poisson-solvability}. The weight $\delta$ fixed in \eqref{ch15:equation:weight-delta-def} satisfies $\delta\in(2-\frac{n}{2},\frac{n}{2})$, hence the shifted weight $\delta_B=\delta-\frac{n}{2}$ lies in $(2-n,0)$; within this interval there are no exceptional weights for the Laplace--Beltrami operator. Moreover, the constraint $\delta>\frac{n+2}{2}-\tau$ in \eqref{ch15:equation:weight-delta-def} guarantees that the source term $f_{i,R} = \mathcal{O}(r^{-\tau-1})$ belongs to $L^2_{-\delta+2}(M^n)$: the controlling radial integral $\int_{R_0}^{\infty} r^{\,n+1-2\delta-2\tau}\,dr$ converges exactly under the condition $\tau>\frac{n+2}{2}-\delta$.
The harmonic equation $\Delta_g u_{i,R}=0$ is algebraically equivalent to the Poisson-type equation
\begin{equation*}
\Delta_g v_{i,R} = -a_R^{-1}\Delta_g(x_i \varphi_R) = -a_R^{-1}f_{i,R}.
\end{equation*}
Apply the Leibniz rule for Laplace--Beltrami operator to decompose the unscaled source term:
\begin{equation*}
f_{i,R} = \varphi_R \Delta_g x_i + 2\langle \nabla_g x_i, \nabla_g \varphi_R \rangle + x_i \Delta_g \varphi_R.
\end{equation*}
The metric decay yields
\begin{equation*}
\Delta_g x_i = \mathcal{O}(r^{-\tau-1}).
\end{equation*}
From Lemma \ref{ch15:lemma:truncation-gradient-integral} with $\beta=R^3$, the gradient admits the uniform bound
\begin{equation*}
|\nabla_g \varphi_R| \leq C R^{-3/2}.
\end{equation*}
From Lemma \ref{ch15:lemma:laplacian-exponential-truncation}, the Laplacian admits the pointwise bound
\begin{equation*}
|\Delta_g \varphi_R| \leq C\left(R^3 d_g^2 + 1\right) e^{-R^3 d_g^2}+CR^{-3}\mathbf 1_A.
\end{equation*}
The additional term has compact support and weighted $L^2$ norm $O(R^{-3})$. The same cutoff contribution in $\nabla\varphi_R$ has weighted $L^2$ norm $O(R^{-3})$, and hence is negligible in every estimate below.
We estimate the weighted $L^2_{-\delta+2}$ norm component by component.

We first estimate the coordinate Laplacian term.

By Lemma \ref{ch15:lemma:term1-core-integral-estimate}, the squared norm is bounded by a constant independent of $R$:
\begin{equation*}
\|\varphi_R \Delta_g x_i\|_{L^2_{-\delta+2}}^2
= \mathcal{O}(1).
\end{equation*}
Moreover, we note that $|\varphi_R-1|=\lambda R^{-3}(1-e^{-R^3d_g^2})\le R^{-3}$ pointwise, hence
\begin{equation}\label{ch15:equation:term1-uniform-convergence}
\|\varphi_R \Delta_g x_i - \Delta_g x_i\|_{L^2_{-\delta+2}}
\leq R^{-3}\|\Delta_g x_i\|_{L^2_{-\delta+2}} \longrightarrow 0
\quad (R\to\infty).
\end{equation}
Next, we estimate the cutoff-gradient term.

The weighted squared norm is written as
\begin{equation*}
\Big\|2\langle \nabla_g x_i, \nabla_g \varphi_R \rangle\Big\|_{L^2_{-\delta+2}}^2
= \int_{M^n} \Big|2\langle \nabla_g x_i, \nabla_g \varphi_R \rangle\Big|^2 \sigma^{-2\delta+4} dV_g.
\end{equation*}
The Riemannian Cauchy-Schwarz inequality yields
\begin{equation*}
\big|\langle \nabla_g x_i, \nabla_g \varphi_R \rangle\big|^2
\leq \big|\nabla_g x_i\big|^2 \big|\nabla_g \varphi_R\big|^2.
\end{equation*}
The gradient of $x_i$ is uniformly bounded on asymptotically flat manifolds, and the weight satisfies $r^{-2\delta+4}\leq C(n,\delta,R_0)\,\bigl(1+d_g\bigr)^{|4-2\delta|}$ on the exterior region, since $r=d_g+2R_0$ on the support of $\lambda$. From Definition \ref{ch15:defn:exponential-truncation}, the full gradient expression reads
\begin{equation*}
\nabla_g\varphi_R=-2\lambda d_g e^{-R^3d_g^2}\nabla_gd_g
-R^{-3}(1-e^{-R^3d_g^2})\nabla_g\lambda .
\end{equation*}
Consequently, the squared cutoff gradient satisfies
\begin{equation*}
|\nabla_g\varphi_R|^2\le 8C_1^2\lambda^2d_g^2e^{-2R^3d_g^2}+CR^{-6}\mathbf1_A .
\end{equation*}
Combining with \eqref{ch15:equation:volume-quant} and \eqref{ch15:equation:distance-two-sided-bound}, and writing $d=d_g$, the Gaussian part of the integral is dominated by
\begin{equation*}
\Big\|2\langle \nabla_g x_i, \nabla_g \varphi_R \rangle\Big\|_{L^2_{-\delta+2}}^2
\leq C \int_{0}^{\infty} d^{\,2} e^{-2R^3 d^2} \bigl(1+d\bigr)^{|4-2\delta|} \bigl(R_0 + d\bigr)^{n-1}\, dd.
\end{equation*}
We use the substitution $t=R^{3/2}d$, which yields $d^2=R^{-3}t^2$ and $dd=R^{-3/2}dt$. Since $R^{-3/2}t\le t$ for $R\ge1$, the remaining polynomial factors satisfy
\begin{equation*}
(1+R^{-3/2}t)^{|4-2\delta|}\bigl(R_0+R^{-3/2}t\bigr)^{n-1}
\le C(n,\delta,R_0)\bigl(1+t^{\,|4-2\delta|+n-1}\bigr).
\end{equation*}
All resulting Gaussian moments are finite. It follows that
\begin{equation*}
\Big\|2\langle \nabla_g x_i, \nabla_g \varphi_R \rangle\Big\|_{L^2_{-\delta+2}}^2
\leq C R^{-9/2} \int_0^\infty t^2 \bigl(1+t^{\,|4-2\delta|+n-1}\bigr) e^{-2t^2} dt
= \mathcal{O}(R^{-9/2}).
\end{equation*}
Taking square root yields
\begin{equation*}
\Big\|2\langle \nabla_g x_i, \nabla_g \varphi_R \rangle\Big\|_{L^2_{-\delta+2}} = \mathcal{O}(R^{-9/4}).
\end{equation*}
We then estimate the cutoff-Laplacian term.

The Euclidean coordinate satisfies $|x_i|\leq r$. Combined with \eqref{ch15:equation:laplacian_phi_r_bound}, the pointwise bound
\begin{equation*}
|x_i \Delta_g \varphi_R|^2 \leq C r^2 \left(R^3 d_g^2 + 1\right)^2 e^{-2R^3 d_g^2}+CR^{-6}r^2\mathbf1_A
\end{equation*}
holds. The fixed-annulus term contributes $O(R^{-6})$ to the squared weighted norm. For the Gaussian part, using \eqref{ch15:equation:volume-quant} and the exact identity $r=d_g+2R_0$ on the support of $\lambda$, and the weight bound $r^{-2\delta+4}\leq C(n,\delta,R_0)\bigl(1+d_g\bigr)^{|4-2\delta|}$ on the thin layer supporting $\Delta_g\varphi_R$, the weighted squared norm is dominated by
\begin{equation*}
\|x_i \Delta_g \varphi_R\|_{L^2_{-\delta+2}}^2
\leq C \int_{0}^{\infty} \bigl(R_0+d\bigr)^{n+1+|4-2\delta|} \left(R^3 d^2 + 1\right)^2 e^{-2R^3 d^2}\, dd.
\end{equation*}
Expand $\left(R^3 d^2+1\right)^2 = R^6 d^4 + 2R^3 d^2 + 1$ and substitute $t = R^{3/2}d$. The three polynomial factors then become $t^4,\ 2t^2,\ 1$, respectively, while $dd$ contributes $R^{-3/2}$ and $(R_0+d)^{n+1+|4-2\delta|}$ stays uniformly bounded by $C(n,\delta,R_0)\bigl(1+t^{\,n+1+|4-2\delta|}\bigr)$ for $R\geq1$. All resulting $t$-integrals are convergent Gaussian moments, hence
\begin{equation*}
\|x_i \Delta_g \varphi_R\|_{L^2_{-\delta+2}}^2 = \mathcal{O}(R^{-3/2}),
\qquad
\|x_i \Delta_g \varphi_R\|_{L^2_{-\delta+2}} = \mathcal{O}(R^{-3/4}).
\end{equation*}
The triangle inequality for norms now yields
\begin{equation*}
\|f_{i,R}\|_{L^2_{-\delta+2}}
\leq \|\varphi_R \Delta_g x_i\|_{L^2_{-\delta+2}}
+ \Big\|2\langle \nabla_g x_i, \nabla_g \varphi_R \rangle\Big\|_{L^2_{-\delta+2}}
+ \|x_i \Delta_g \varphi_R\|_{L^2_{-\delta+2}}.
\end{equation*}
Substituting the decay estimates yields
\begin{equation}\label{ch15:equation:fir_weighted_norm}
\|f_{i,R}\|_{L^2_{-\delta+2}} = \mathcal{O}(1) + \mathcal{O}(R^{-9/4}) + \mathcal{O}(R^{-3/4}) = \mathcal{O}(1).
\end{equation}
The leading $\mathcal{O}(1)$ contribution comes from $\varphi_R\Delta_g x_i$, which converges to $\Delta_g x_i$ in $L^2_{-\delta+2}$ as $R\to\infty$ by \eqref{ch15:equation:term1-uniform-convergence}. The contributions from the gradient and Laplacian terms vanish as $R\to\infty$.
The interval \eqref{ch15:equation:weight-delta-def} is nonempty exactly under $\tau>1$: the endpoint condition $\frac{n+2}{2}-\tau<\frac{n}{2}$ is equivalent to $\tau>1$, while $2-\frac{n}{2}<\frac{n}{2}$ is equivalent to $n>2$; hence $\max\{2-\frac{n}{2},\frac{n+2}{2}-\tau\}<\frac{n}{2}$, and a weight $\delta$ in this nonempty open interval can always be chosen. The shifted weight $\delta_B=\delta-\frac{n}{2}$ lies in $(2-n,0)$, an interval containing no exceptional weights in the sense of Lemma \ref{ch15:lemma:weighted-poisson-solvability}; the constraint $\delta>\frac{n+2}{2}-\tau$ is precisely the condition that the source term belongs to $L^2_{-\delta+2}(M^n)$, as already verified in \eqref{ch15:equation:fir_weighted_norm}.
By the constraint $\delta>\frac{n+2}{2}-\tau$ in \eqref{ch15:equation:weight-delta-def} and the estimate \eqref{ch15:equation:fir_weighted_norm}, the unscaled source term satisfies $f_{i,R} \in L^2_{-\delta+2}(M^n)$. Since $0<a_R^{-1}\leq2$ for $R\geq2$, \eqref{ch15:equation:fir_weighted_norm} yields
\begin{equation}\label{ch15:equation:fir_h_1_norm}
\|a_R^{-1}f_{i,R}\|_{L^2_{-\delta+2}} = \mathcal{O}(1).
\end{equation}
By the weighted Poisson solvability lemma (Lemma \ref{ch15:lemma:weighted-poisson-solvability}), whose solvability hypothesis $a_R^{-1}f_{i,R}\in L^2_{-\delta+2}(M^n)$ is verified by \eqref{ch15:equation:fir_h_1_norm}, there exists a unique solution $v_{i,R}\in W^{2,2}_{-\delta}(M^n)$ of the equation $\Delta_g v_{i,R} = -a_R^{-1}f_{i,R}$ such that
\begin{equation}\label{ch15:equation:weighted_energy_estimate}
\|v_{i,R}\|_{W^{2,2}_{-\delta}}
\leq C \|a_R^{-1}f_{i,R}\|_{L^2_{-\delta+2}}.
\end{equation}
Since $W^{2,2}_{-\delta}(M^n) \hookrightarrow H^1_{-\delta}(M^n)$ continuously (by the definitions in item (xiii) of Section \ref{ch15:subsection:notation-convention}), substituting \eqref{ch15:equation:fir_h_1_norm} into the above inequality yields
\begin{equation*}
\|v_{i,R}\|_{H^1_{-\delta}(M^n)} \leq C.
\end{equation*}
The sequence $\{v_{i,R}\}$ is uniformly bounded in $H^1_{-\delta}$; the terms involving $\nabla_g\varphi_R$ and $\Delta_g\varphi_R$ vanish as $R\to\infty$, while $a_R^{-1}\varphi_R\Delta_g x_i$ converges to $\Delta_g x_i$. A subsequential limit $v_i\in H^1_{-\delta}$ satisfies $\Delta_g(x_i+v_i)=0$, that is, the function $u_i=x_i+v_i$ is harmonic.
Moreover, the source $f_{i,R}=\Delta_g(x_i\varphi_R)\in C^\infty(M^n)$, since $\varphi_R\in C^\infty(M^n)$ by Lemma \ref{ch15:lemma:truncation-smoothness} and $x_i$ is smooth on all of $M^n$ by the extension convention of item (xv) in Section \ref{ch15:subsection:notation-convention}; hence Lemma \ref{ch15:lemma:elliptic-regularity-manifold} applied to $\Delta_g v_{i,R}=-a_R^{-1}f_{i,R}$ yields $v_{i,R}\in C^\infty(M^n)$, and consequently $u_{i,R}=a_R^{-1}x_i\varphi_R+v_{i,R}\in C^\infty(M^n)$.

\medskip
Suppose now that $\frac{n-2}{2}<\tau\le1$; in this range we use the weighted construction.

\noindent This case occurs only for $n=3$. Fix $\tau'\in(\frac12,\tau)$ and define $\kappa=1-\tau'\in(0,\frac12)$. Bartnik's weighted convention yields
\begin{equation*}
\int_{r\gg1}|r^{-\tau-1}|^pr^{-p(\kappa-2)-3}\,r^{2}\,dr
\le C+C\int^\infty r^{p(\tau'-\tau)-1}\,dr<\infty
\end{equation*}
in dimension three, because $\tau'<\tau$. It follows that $-\Delta_gx_i\in L^p_{\kappa-2}$ for every finite $p$. Fix a finite $p>3$. Since $0<\kappa<1/2$, the weight is nonexceptional. Bartnik's Proposition 2.2 yields both the Fredholm property and
\begin{equation*}
N(\Delta_g,\kappa)=N_0(\kappa)=1,
\end{equation*}
because the constants are the only Euclidean harmonic polynomials in the corresponding growth range. The dual weight is $2-n-\kappa=-1-\kappa$, for which $N_0(-1-\kappa)=0$. Consequently, Bartnik's Corollary 2.3 yields $\operatorname{ind}\Delta_g=1$, and hence
\begin{equation*}
\dim\operatorname{coker}\Delta_g
=\dim\ker\Delta_g-\operatorname{ind}\Delta_g
=1-1=0.
\end{equation*}
Thus $\Delta_g:W^{2,p}_{\kappa}\to L^p_{\kappa-2}$ is surjective \cite[Proposition 2.2 and Corollary 2.3]{ch15:Bartnik1986}, and there exists $w_i\in W^{2,p}_{\kappa}$ solving
\begin{equation*}
\Delta_gw_i=-\Delta_gx_i;
\end{equation*}
the weighted solution is determined up to an additive constant. The weighted Morrey estimate and rescaled Schauder estimates on dyadic annuli give
\begin{equation*}
w_i=O(r^{\kappa}),\qquad \nabla w_i=O(r^{\kappa-1}),\qquad \nabla^2w_i=O(r^{\kappa-2}).
\end{equation*}
The function $u_i=x_i+w_i$ is smooth by Lemma \ref{ch15:lemma:elliptic-regularity-manifold}. At $\tau=1$, writing $\tau'=1-\epsilon$ yields \eqref{ch15:equation:harmonic-decomp-barrier-endpoint}.

Uniqueness in the full sublinear class requires an end expansion rather than the vanishing of the gradient alone. Let $h$ be the difference of two such solutions, so that $\Delta_gh=0$ and $h=o(r)$. On the asymptotic end the harmonic equation expands as follows.
\begin{equation*}
\Delta_gh=g^{ij}\partial_i\partial_jh-g^{ij}\Gamma^k_{ij}\partial_kh,
\qquad
g^{ij}-\delta^{ij}=O(r^{-\tau}),
\qquad
g^{ij}\Gamma^k_{ij}=O(r^{-\tau-1}),
\end{equation*}
with the corresponding local H\"older control supplied by smooth asymptotic flatness. Meyers' expansion for solutions with $U=o(r)$ therefore yields a constant $c$ such that $h(x)\to c$ as $r\to\infty$ \cite[Theorem 3 and Corollary 2]{ch15:Meyers1963}. For every sufficiently large coordinate ball $B_R$, the maximum principle yields
\begin{equation*}
\sup_{B_R}|h-c|\leq\sup_{\partial B_R}|h-c|\longrightarrow0
\qquad(R\to\infty).
\end{equation*}
It follows that $h\equiv c$ on the one-ended manifold. Hence the modified harmonic functions are unique up to additive constants in the entire sublinear class.
\end{proof}
\begin{remark}\label{ch15:remark:weighted-harmonic-construction}
The weight parameter fixed in \eqref{ch15:equation:weight-delta-def} satisfies $\delta\in(2-\frac{n}{2},\frac{n}{2})$, hence the shifted weight $\delta_B=\delta-\frac{n}{2}\in(2-n,0)$, an interval containing no exceptional weights. For any $\delta'>\delta$, the embedding $H^1_{-\delta} \hookrightarrow L^2_{-\delta'}$ is compact. The constraint $\delta>\frac{n+2}{2}-\tau$ in the choice of $\delta$ ensures that the unscaled source term $f_{i,R} = \mathcal{O}(r^{-\tau-1})$ belongs to $L^2_{-\delta+2}(M^n)$, since the controlling radial integral $\int^{\infty} r^{\,n+1-2\delta-2\tau}\,dr$ converges precisely under the condition $\tau>\frac{n+2}{2}-\delta$; since the interval $(2-n,0)$ contains no exceptional weights for $\Delta_g$, Bartnik's isomorphism result \cite[Proposition 2.2]{ch15:Bartnik1986}, used in Lemma \ref{ch15:lemma:weighted-poisson-solvability}, yields unique solvability of the Poisson equation in the weighted Sobolev spaces.
\end{remark}
\begin{remark}\label{ch15:remark:n3-clarification}
The $\epsilon$-neighborhood of an $(n-1)$-dimensional compact hypersurface has volume $\operatorname{Vol}(N_\epsilon(\mathcal{H}))=\mathcal{O}(\epsilon)$; by Lemma \ref{ch15:lemma:global-smooth-distance-construction}, the volume $\operatorname{Vol}(\mathcal{H}_{2\epsilon})$ is also $\mathcal{O}(\epsilon)$. On its transition layer, the singularity-cutoff component $\chi_\epsilon$ of Definition \ref{ch15:defn:double-layer-exponential-truncation} is $\theta\bigl((|s_{\mathcal H}|-\epsilon)/\epsilon\bigr)$ with $\theta'$ bounded and $|\nabla_g s_{\mathcal H}|\leq C$. Hence the gradient bound $|\nabla_g\chi_\epsilon|\leq C/\epsilon$ yields
\begin{equation*}
\int_{\mathcal{H}_{2\epsilon}} |\nabla_g\chi_\epsilon|^2\,dV_g \leq \frac{C^2}{\epsilon^2}\cdot\mathcal{O}(\epsilon) = \mathcal{O}(\epsilon^{-1}).
\end{equation*}
The factor $|\nabla_g\chi_\epsilon|$ and the layer volume quantify the singular-layer cutoff interaction.
\end{remark}
\subsection{Global Convergence of Harmonic Function Sequences}
\label{ch15:subsection:harmonic-sequence-convergence}
Having constructed the modified harmonic functions in Subsection \ref{ch15:subsection:modified-harmonic-sequence}, we now pass to global harmonic limits and derive the asymptotics required in the mass formula. The next lemma establishes both convergence and the expansion $u_i = x_i + w_i$, with $w_i = o(r^{1-\min(\tau,n-1)+\epsilon})$ for every $\epsilon>0$.
\begin{lemma}\label{ch15:lemma:harmonic-asymptotic-expansion}
Let $(M^n,g)$ with $n\geq3$ be an asymptotically flat manifold in the sense of Definition \ref{ch15:defn:asymptotically-flat-manifold}.
Let $u_i\in C^\infty(M^n)$ be the global harmonic functions supplied directly by Proposition \ref{ch15:proposition:modified-harmonic-existence} in Case 2, or obtained as subsequential limits of its modified harmonic family in Case 1.
Decompose each harmonic coordinate function as $u_i = x_i + w_i$. Then for every $\epsilon>0$ the perturbation term satisfies the Bartnik-type decay estimates with $\epsilon$-loss
\begin{equation}\label{ch15:equation:harmonic-decomp-u}
\begin{aligned}
w_i &= o\!\left(r^{1-\min(\tau,n-1)+\epsilon}\right),\\
\nabla_g w_i &= \mathcal{O}\!\left(r^{-\min(\tau,n-1)+\epsilon}\right),\\
\nabla_g^2 w_i &= \mathcal{O}\!\left(r^{-\min(\tau,n-1)-1+\epsilon}\right)
\end{aligned}
\end{equation}
as $r\to\infty$ on $M^n\setminus\overline{B_{R_0}}$, throughout the full Bartnik range $\tau>\frac{n-2}{2}$ used in the mass theorems.
Furthermore, for every $\epsilon>0$ the Riemannian gradient satisfies
\begin{equation}\label{ch15:equation:grad-u-asymp}
\nabla_g u_i = e_i + \mathcal{O}\!\left(r^{-\min(\tau,n-1)+\epsilon}\right).
\end{equation}
In the asymptotic coordinate chart, the metric and its inverse satisfy the expansions
\begin{equation}\label{ch15:equation:metric-asymp-g}
g_{ij}=\delta_{ij}+\mathcal{O}(r^{-\tau}),\quad g^{ij}=\delta^{ij}+\mathcal{O}(r^{-\tau}).
\end{equation}
\end{lemma}
\begin{proof}
For Case 2 of Proposition \ref{ch15:proposition:modified-harmonic-existence}, the assertions follow directly from \eqref{ch15:equation:harmonic-decomp-barrier}--\eqref{ch15:equation:harmonic-decomp-barrier-endpoint}. We therefore concentrate on Case 1, for which Proposition \ref{ch15:proposition:modified-harmonic-existence} yields
\begin{equation}\label{ch15:equation:uharm-decomp}
u_{i,R} = a_R^{-1}x_i\varphi_R + v_{i,R}.
\end{equation}
The correction term $v_{i,R}$ satisfies the uniform weighted Sobolev bound
\begin{equation}\label{ch15:equation:vnorm-bound}
\|v_{i,R}\|_{H^1_{-\delta}(M^n)} \leq C,
\end{equation}
where the constant $C>0$ is independent of $R$ for $R\geq2$.
The weight parameter $\delta$ is the one fixed in Proposition \ref{ch15:proposition:modified-harmonic-existence} (see \eqref{ch15:equation:weight-delta-def}): it satisfies
\begin{equation*}
\delta\in\left(2-\frac{n}{2},\ \frac{n}{2}\right),
\end{equation*}
equivalently, the shifted weight $\delta_B=\delta-\frac{n}{2}$ lies in $(2-n,0)$, an interval containing no exceptional weights in the sense of Lemma \ref{ch15:lemma:weighted-poisson-solvability}. When $\tau<n-1$, the weight $\delta$ can be chosen arbitrarily close to the endpoint $\frac{n+2}{2}-\tau$, which then exceeds $2-\frac{n}{2}$; when $\tau\ge n-1$ the endpoint $\frac{n+2}{2}-\tau$ lies at or below $2-\frac{n}{2}$, the constraint $\delta>\frac{n+2}{2}-\tau$ is no longer binding, and the shifted weight $\delta_B$ may be taken arbitrarily anywhere in the admissible interval $(2-n,0)$. This weighted route is available in the range $\tau>1$ (Case 1 of Proposition \ref{ch15:proposition:modified-harmonic-existence}); the complementary range $\frac{n-2}{2}<\tau\le1$ is covered by the nonexceptional weighted construction of Case 2, which supplies the pointwise orders \eqref{ch15:equation:harmonic-decomp-barrier} directly. The conclusions below therefore hold in both cases.
The estimate \eqref{ch15:equation:vnorm-bound} states the uniform boundedness of the correction sequence
\begin{equation*}
\sup_{R\geq2}\|v_{i,R}\|_{H^1_{-\delta}(M^n)}\le C<\infty.
\end{equation*}
By the Banach--Alaoglu theorem, a bounded sequence in the Hilbert space $H^1_{-\delta}(M^n)$ admits a weakly convergent subsequence. In addition, Lemma \ref{ch15:lemma:weight-sobolev-embed} yields local convergence of the elliptic correction family:
\begin{equation*}
v_{i,R}\longrightarrow w_i\quad\text{in }C^{2,\alpha}_{\mathrm{loc}}\big(M^n\setminus \overline{B_{R_0}}\big),
\end{equation*}
because each $v_{i,R}$ solves a uniformly elliptic equation on the exterior domain by Proposition \ref{ch15:proposition:modified-harmonic-existence}. Passing to a further subsequence (still denoted by $R\to\infty$), we obtain a limit $w_i\in H^1_{-\delta}(M^n)$ such that
\begin{equation*}
v_{i,R}\rightharpoonup w_i \text{ weakly in } H^1_{-\delta}(M^n),\qquad
\lim_{R\to\infty} v_{i,R}(p)=w_i(p),\quad \forall\,p\in M^n\setminus\overline{B_{R_0}}.
\end{equation*}
The limit satisfies $\Delta_g w_i=-\Delta_g x_i$, whose source is generally nonzero in nonharmonic asymptotic coordinates.
The exponential cutoff function and its normalizing factor satisfy the pointwise limit property
\begin{equation*}
\lim_{R\to\infty}a_R^{-1}\varphi_R(p) = 1,\quad \forall\,p\in M^n\setminus \overline{B_{R_0}},
\qquad a_R=1-R^{-3}.
\end{equation*}
Taking the pointwise limit of \eqref{ch15:equation:uharm-decomp} as $R\to\infty$ and setting $w_i = \lim_{R\to\infty} v_{i,R}$, we obtain
\begin{equation}\label{ch15:equation:harm-decomp-final}
u_i = x_i + w_i.
\end{equation}
Each $u_{i,R}$ is harmonic by Proposition \ref{ch15:proposition:modified-harmonic-existence}.
More precisely, applying the quantitative Schauder estimate of Lemma \ref{ch15:lemma:elliptic-regularity-manifold} to the difference sequence $u_{i,R_j}-u_{i,R_k}$ (which is harmonic), combined with the local $L^2$ convergence, shows that the sequence is Cauchy in $C^{2,\alpha}$ on compact sets; hence the limit is smooth and satisfies $\Delta_g(x_i+w_i)=0$.
Thus $\Delta_g u_i = 0$ holds globally on $M^n$.
Since $v_{i,R}\in H^1_{-\delta}(M^n)$ and a subsequence converges weakly to $w_i$ in $H^1_{-\delta}(M^n)$, we have $w_i\in H^1_{-\delta}(M^n)$.
Combined with Definition \ref{ch15:defn:weighted-sobolev-space}, the limit satisfies $w_i\in W^{2,2}_{-\delta}(M^n)$. Indeed, the uniform bound \eqref{ch15:equation:weighted_energy_estimate} yields a weakly convergent $W^{2,2}_{-\delta}$ subsequence, whose limit coincides with $w_i$ by uniqueness of the weak $H^1_{-\delta}$ limit. Moreover, we have
\begin{equation*}
\Delta_g w_i=-\Delta_g x_i=\mathcal O(r^{-\tau-1}).
\end{equation*}
To convert weighted integrability into a pointwise bound, we fix $x$ in a distant dyadic annulus and put $\rho=r(x)$. The scale-invariant local estimate for the uniformly elliptic equation $\Delta_gw_i=f_i$ yields
\begin{equation}\label{ch15:equation:scaled-elliptic-mean-value}
|w_i(x)|\le C\left(\rho^{-n/2}\|w_i\|_{L^2(B_{\rho/2}(x))}
+\rho^2\|f_i\|_{L^\infty(B_{\rho/2}(x))}\right),
\end{equation}
where $C$ is independent of $\rho$. Set $L=1-\min(\tau,n-1)$. To obtain the little-o estimate at a prescribed exponent $\delta_B>L$, it suffices to consider $L<\delta_B<0$, since the conclusion becomes weaker as the exponent increases. For such an exponent, we first choose $\delta_{0,B}\in(L,\delta_B)$ and perform the preceding weighted construction with $\delta_0=\delta_{0,B}+n/2$. This weight is admissible by the same endpoint analysis. The weighted elliptic embedding makes every such correction decay. Consequently, the difference between corrections obtained at two admissible weights is harmonic and tends to zero at infinity. For every fixed point, the maximum principle on an exhausting sequence of coordinate balls bounds its absolute value there by the supremum on the outer boundary, which tends to zero. Hence the difference is identically zero, and the construction yields the same global harmonic function, which we use in the remainder of the proof. Writing $\delta_{0,B}=\delta_0-n/2$, the first term on the right-hand side of \eqref{ch15:equation:scaled-elliptic-mean-value} is bounded by
\begin{equation*}
C\rho^{\delta_{0,B}}\left(\int_{B_{\rho/2}(x)}|w_i|^2r^{-2\delta_0}\,dV_g\right)^{1/2}
\le C\rho^{\delta_{0,B}}\|w_i\|_{L^2_{-\delta_0}(M^n)}.
\end{equation*}
The source contribution is $O(\rho^{1-\tau})$, and $1-\tau<\delta_{0,B}$ by the choice of the lower endpoint $L$. Consequently, the global weighted estimate yields
\begin{equation*}
w_i=O(r^{\delta_{0,B}})=o(r^{\delta_B}).
\end{equation*}
Since $\delta_B>L$ can be chosen arbitrarily close to $L$, and the construction may be performed at each such admissible weight, we obtain
\begin{equation}\label{ch15:equation:w-sublinear}
w_i=o(r^{\delta_B}),\qquad
w_i=o\bigl(r^{1-\min(\tau,n-1)+\epsilon}\bigr)
\end{equation}
for every $\epsilon>0$. The strict inequality $\delta_{0,B}<\delta_B$ therefore converts the weighted bound into the required pointwise little-o decay.
For functions satisfying a uniformly elliptic equation on dyadic annuli, unit-scale interior estimates applied to the rescaled function on a fixed annulus lower the decay exponent by one order per derivative:
\begin{equation}\label{ch15:equation:grad-asympt-rule}
w=\mathcal{O}(r^k)\ \text{and}\ \Delta_g w=\mathcal{O}(r^{k-2}) \ \Longrightarrow\ \nabla_g w=\mathcal{O}(r^{k-1}),\quad \nabla_g^2 w=\mathcal{O}(r^{k-2}),
\end{equation}
which is the scaling content of the weighted elliptic estimates of \cite{ch15:Bartnik1986}. Applying \eqref{ch15:equation:grad-asympt-rule} to $w_i$ with $k=1-\min(\tau,n-1)+\epsilon$, using $\Delta_g w_i=\mathcal{O}(r^{-\tau-1})=\mathcal{O}(r^{k-2})$ (since $\tau\ge\min(\tau,n-1)$), we obtain
\begin{equation}\label{ch15:equation:w-grad-asympt}
\begin{aligned}
\nabla_g w_i &= \mathcal{O}\!\left(r^{-\min(\tau,n-1)+\epsilon}\right),\\
\nabla_g^2 w_i &= \mathcal{O}\!\left(r^{-\min(\tau,n-1)-1+\epsilon}\right)
\end{aligned}
\end{equation}
Apply the Riemannian gradient to both sides of \eqref{ch15:equation:harm-decomp-final}:
\begin{equation}\label{ch15:equation:grad-split}
\nabla_g u_i = \nabla_g x_i + \nabla_g w_i.
\end{equation}
For Euclidean coordinate functions on the asymptotic chart, the components of the Riemannian gradient are $(\nabla_g x_i)^j = g^{jk}\partial_k x_i = g^{ji}$, hence the metric perturbation in \eqref{ch15:equation:metric-asymp-g} yields
\begin{equation}\label{ch15:equation:coord-grad}
\nabla_g x_i = e_i + \mathcal{O}\big(r^{-\tau}\big).
\end{equation}
Substitution of \eqref{ch15:equation:coord-grad} and \eqref{ch15:equation:w-grad-asympt} into \eqref{ch15:equation:grad-split} yields a common error envelope because $\min(\tau,n-1)\le\tau$. The gradient expansion is therefore
\begin{equation*}
\nabla_g u_i = e_i + \mathcal{O}\!\left(r^{-\min(\tau,n-1)+\epsilon}\right).
\end{equation*}
Finally, the expansions of $g_{ij}$ and $g^{ij}$ with exponent $\tau$ are direct restatements of Definition \ref{ch15:defn:asymptotically-flat-manifold} with $\tau > \frac{n-2}{2}$.

\end{proof}
\begin{remark}\label{ch15:remark:tau-prime-convention}
General existence and asymptotic properties of harmonic functions on complete manifolds are treated in \cite{ch15:LiTam1987,ch16:Colding1997}. The cap at the exponent $n-1$ corresponds to the dipole scale $w=\mathcal O(r^{2-n})$ when $\tau>n-1$. The main theorems use the estimates at exponents $\tau'\in\bigl(\frac{n-2}{2},\min(\tau,n-1)\bigr)$.
The strict exponent $\tau'<\min(\tau,n-1)$ has two sources. In Case 1, when $\tau<n-1$, the weight $\delta$ approaches but does not equal $\frac{n+2}{2}-\tau$; when $\tau\ge n-1$, the shifted weight is free in $(2-n,0)$ and the dipole scale is approached from above. In Case 2 the source inclusion requires $\tau'<\tau$, since the radial integral contains $\int^\infty r^{p(\tau'-\tau)-1}\,dr$. Consequently, Lemma \ref{ch15:lemma:harmonic-asymptotic-expansion} is stated for every $\epsilon>0$. At $\tau=1$, the choice $\tau'=1-\epsilon$ yields \eqref{ch15:equation:harmonic-decomp-barrier-endpoint}.
\end{remark}
\begin{lemma}\label{ch15:lemma:harmonic-coordinate-chart}
Let $(M^n,g)$ with $n\ge3$ be an asymptotically flat manifold in the sense of Definition \ref{ch15:defn:asymptotically-flat-manifold}, with decay exponent $\tau>\frac{n-2}{2}$, and let $\{u_i\}_{i=1}^n$ be the global harmonic functions from Lemma \ref{ch15:lemma:harmonic-asymptotic-expansion}. Then there exist radii $R_1\ge R_0$ and $R'>0$, an open connected subset $D\subset M^n\setminus B_{R_1}$, and an exterior region $V=\mathbb R^n\setminus\overline{B_{R'}}$ such that
\begin{equation*}
u=(u_1,\dots,u_n)\colon D\longrightarrow V
\end{equation*}
is a diffeomorphism. Thus $u$ defines a harmonic coordinate chart on the exterior region $D$. The complement $M\setminus D$ is compact. We denote the coordinate balls of this chart by
\begin{equation*}
B'_R := \bigl\{p\in D:\ |u(p)|<R\bigr\}\cup (M\setminus D),\qquad \partial B'_R=\{|u|=R\}
\end{equation*}
for $R>R'$.
In the $u$-coordinates the metric takes the form $g'=\delta+h'$ with
\begin{equation}\label{ch15:equation:metric-in-u-coords}
h'_{jl}=\mathcal{O}\!\left(r^{-\min(\tau,n-1)+\epsilon}\right),\qquad
\partial_k h'_{jl}=\mathcal{O}\!\left(r^{-\min(\tau,n-1)-1+\epsilon}\right)
\end{equation}
for every $\epsilon>0$, and the harmonic coordinate condition holds exactly:
\begin{equation}\label{ch15:equation:harmonic-coordinate-condition}
\partial_j\bigl(\sqrt{g'}\,g'^{\,jl}\bigr)=0,\qquad l=1,\dots,n.
\end{equation}
\end{lemma}
\begin{proof}
By Lemma \ref{ch15:lemma:harmonic-asymptotic-expansion}, the coordinate derivatives of $u_i$ satisfy
\begin{equation*}
\partial_j u_i=\delta_{ij}+\partial_jw_i=\delta_{ij}+\mathcal O(r^{-\min(\tau,n-1)+\epsilon}).
\end{equation*}
Thus $u$ is a local diffeomorphism on $E=M^n\setminus B_{R_1}$ for sufficiently large $R_1$. Let $F=\{r\ge R_1\}$, including its compact inner boundary, and recall that $F$ is connected and one-ended. Choose $R'$ larger than the maximum of $|u|$ on the inner boundary and put
\begin{equation*}
D=\{p\in F:|u(p)|>R'\},\qquad Q=\{p\in F:|u(p)|\le R'\}.
\end{equation*}
Since $u=x+o(r)$, the closed set $Q$ is bounded in the radial coordinate and hence compact in $F$. Since $F$ is one-ended, the complement $D=F\setminus Q$ has exactly one noncompact component. To exclude a compact component $C$ of $D$, observe that $|u|^2$ is subharmonic on $F$:
\begin{equation*}
\Delta_g|u|^2=2\sum_{i=1}^n|\nabla_gu_i|^2\geq0.
\end{equation*}
The boundary values of $|u|$ on any such compact component are at most $R'$, either on the level set $|u|=R'$ or on the inner boundary of $F$, where $R'$ was chosen larger than every value of $|u|$. The maximum principle would therefore imply $|u|\leq R'$ throughout $C$, contradicting the definition of $D$. Hence no compact component occurs, and $D$ is connected.

If $C\subset V:=\{|y|>R'\}$ is compact, its preimage is radially bounded by $u=x+o(r)$. It stays away from the inner boundary because $R'$ exceeds the maximum of $|u|$ there, and it stays away from $|u|=R'$ because $C$ has positive distance from that level. Thus $u^{-1}(C)$ is compact in $D$. Consequently, $u:D\to V$ is a proper local diffeomorphism and hence a finite covering of $V$. Since $D$ is connected and $V$ is simply connected for $n\ge3$, this covering is one-sheeted. Therefore $u$ is a diffeomorphism onto the exterior region $V$. Moreover $M\setminus D=B_{R_1}\cup Q$ is compact, and the balls $B'_R$ exhaust $M$. These are the only conclusions used below.

In the $u$-coordinates, the inverse Jacobian is $(I+\mathcal O(r^{-\min(\tau,n-1)+\epsilon}))^{-1}$, and $w=o(r)$ implies $r\asymp|u|$. We then insert the transformation law $g'_{jl}=g_{ab}(\partial x_a/\partial u_j)(\partial x_b/\partial u_l)$. Differentiating this expression by the chain rule proves \eqref{ch15:equation:metric-in-u-coords}. The capped exponent $n-1$ corresponds to the dipole scale $w=\mathcal O(r^{2-n})$. In $u$-coordinates:
\begin{equation*}
0=\Delta_gu_l=\frac{1}{\sqrt{g'}}\partial_j\bigl(\sqrt{g'}\,g'^{jl}\bigr),
\end{equation*}
which is exactly \eqref{ch15:equation:harmonic-coordinate-condition}.
\end{proof}
\begin{lemma}\label{ch15:lemma:sharp-mass-identity}
Let $(M^n,g)$ with $n\ge3$ be an asymptotically flat manifold in the sense of Definition \ref{ch15:defn:asymptotically-flat-manifold}, with decay exponent $\tau>\frac{n-2}{2}$ (recall that Definition \ref{ch15:defn:asymptotically-flat-manifold} includes $R_g\in L^1(M^n)$), and let $\{u_i\}_{i=1}^n$ and $B'_R$ be as in Lemma \ref{ch15:lemma:harmonic-coordinate-chart}. Then
\begin{equation}\label{ch15:equation:sharp-mass-identity}
\admfactor\,m_{\mathrm{ADM}} = \lim_{R\to\infty}\ \frac12\int_{\partial B'_R}\partial_\nu\Bigl(\sum_{i=1}^n|\nabla_g u_i|^2\Bigr)\,dA,
\end{equation}
where $\partial_\nu$ denotes the outward $g$-unit normal derivative of $\partial B'_R$. More precisely, let
\begin{equation}\label{ch15:equation:u-adm-flux}
F(R):=\int_{\partial B'_R}A'_l\,\nu^l\,dA,\qquad A'_l:=\sum_{j=1}^n\partial_j g'_{jl}-\partial_l\operatorname{tr}g',
\end{equation}
denote the ADM flux at radius $R$ computed in the $u$-coordinates. Then the two sides of \eqref{ch15:equation:sharp-mass-identity} compare with $F(R)$ at radius $R$ as
\begin{equation}\label{ch15:equation:flux-sharp-comparison}
\frac12\int_{\partial B'_R}\partial_\nu\Bigl(\sum_{i=1}^n|\nabla_g u_i|^2\Bigr)\,dA = F(R) + \mathcal{O}\bigl(R^{\,n-2\min(\tau,n-1)-2+2\epsilon}\bigr)
\end{equation}
for regular values $R$ of $|u|^2$ (dense by Sard's theorem) and every $\epsilon>0$, the remainder tending to zero for $\epsilon<\min(\tau,n-1)-\frac{n-2}{2}$ (such an $\epsilon>0$ always exists, since $\min(\tau,n-1)>\frac{n-2}{2}$; in the range of primary interest---in particular for $\tau\le n-1$, or after reduction via the $\tau'$-convention of Remark \ref{ch15:remark:tau-prime-convention}---this vanishing condition is unchanged), and Bartnik's coordinate-independence theorem \cite{ch15:Bartnik1986} yields $F(R)\to\admfactor\,m_{\mathrm{ADM}}$ as $R\to\infty$.
\end{lemma}
\begin{proof}
Throughout this proof, we work in the harmonic coordinate chart of Lemma \ref{ch15:lemma:harmonic-coordinate-chart} and write $g'=\delta+h'$, where $h'$ obeys \eqref{ch15:equation:metric-in-u-coords}.

\medskip
We first linearize against the harmonic coordinate condition.

\noindent The determinant expansion $\sqrt{g'}=1+\frac12\operatorname{tr}h'+\mathcal{O}(|h'|^2)$ and the inverse expansion $g'^{\,jl}=\delta^{jl}-h'_{jl}+\mathcal{O}(|h'|^2)$ give
\begin{equation*}
\sqrt{g'}\,g'^{\,jl}=\delta^{jl}-h'_{jl}+\frac12\bigl(\operatorname{tr}h'\bigr)\delta^{jl}+\mathcal{O}\bigl(|h'|^2\bigr).
\end{equation*}
Differentiating and using the exact harmonic coordinate condition \eqref{ch15:equation:harmonic-coordinate-condition}:
\begin{equation}\label{ch15:equation:harmonic-divergence-linear}
\sum_{j=1}^n\partial_j h'_{jl}=\frac12\,\partial_l\operatorname{tr}h'+Q_l,\qquad Q_l=\mathcal{O}\bigl(r^{-2\min(\tau,n-1)-1+2\epsilon}\bigr),
\end{equation}
where $Q_l=\partial_j\mathcal{O}(|h'|^2)=\mathcal{O}\bigl(|h'|\,|\partial h'|\bigr)=\mathcal{O}(r^{-2\min(\tau,n-1)-1+2\epsilon})$ by \eqref{ch15:equation:metric-in-u-coords}.

\medskip
Next, we compute the ADM integrand in the $u$-coordinates.

\noindent The ADM integrand computed in the $u$-chart is
\begin{equation*}
A'_l:=\sum_{j=1}^n\partial_j g'_{jl}-\partial_l\operatorname{tr}g'
=\sum_{j=1}^n\partial_j h'_{jl}-\partial_l\operatorname{tr}h'
=-\frac12\,\partial_l\operatorname{tr}h'+Q_l,
\end{equation*}
where the last equality is \eqref{ch15:equation:harmonic-divergence-linear}. On the other hand, since $\partial_j u_i=\delta_{ij}$ in the $u$-coordinates:
\begin{equation*}
\sum_{i=1}^n|\nabla_g u_i|^2=\sum_{i=1}^n g'^{\,jl}\partial_j u_i\,\partial_l u_i=\sum_{i=1}^n g'^{\,ii}=\operatorname{tr}\bigl(g'^{-1}\bigr)=n-\operatorname{tr}h'+\mathcal{O}\bigl(|h'|^2\bigr),
\end{equation*}
and therefore, with $\nu$ the outward unit normal of $\partial B'_R$:
\begin{equation}\label{ch15:equation:flux-vs-adm}
\begin{aligned}
\frac12\,\partial_\nu\sum_{i=1}^n|\nabla_g u_i|^2
&=-\frac12\,\partial_\nu\operatorname{tr}h'+\mathcal{O}\bigl(|h'|\,|\partial h'|\bigr)\\
&=A'_l\,\nu^l+\widetilde Q,\\
\widetilde Q&=\mathcal{O}\bigl(r^{-2\min(\tau,n-1)-1+2\epsilon}\bigr).
\end{aligned}
\end{equation}
Replacing the $g$-unit normal by the Euclidean normal introduces an error of order $\mathcal{O}(|h'|\,|\partial h'|)$. The same estimate applies when the $g$-surface element is replaced by the Euclidean one. Both errors are absorbed into $\widetilde Q$.

\medskip
We then show that the remainder vanishes.

\noindent Since $\partial B'_R$ is $o(R)$-close to the Euclidean sphere of radius $R$ and $g'=\delta+o(1)$, its surface element satisfies $dA=\mathcal{O}(R^{n-1})$. Integrating \eqref{ch15:equation:flux-vs-adm} over $\partial B'_R$ yields
\begin{equation}\label{ch15:equation:remainder-flux}
\frac12\int_{\partial B'_R}\partial_\nu\sum_{i=1}^n|\nabla_g u_i|^2\,dA=\int_{\partial B'_R}A'_l\nu^l\,dA+\mathcal{O}\bigl(R^{\,n-2\min(\tau,n-1)-2+2\epsilon}\bigr),
\end{equation}
and $n-2\min(\tau,n-1)-2+2\epsilon<0$ holds whenever $\epsilon<\min(\tau,n-1)-\frac{n-2}{2}$, which is compatible with $\epsilon>0$ because $\min(\tau,n-1)>\frac{n-2}{2}$ always holds under $\tau>\frac{n-2}{2}$ with $n\ge3$; choosing such an $\epsilon$, the $u$-chart still satisfies Bartnik's decay hypothesis, since $h'=\mathcal{O}(r^{-\min(\tau,n-1)+\epsilon})$ with $\min(\tau,n-1)-\epsilon>\frac{n-2}{2}$ by \eqref{ch15:equation:metric-in-u-coords}.

\medskip
Finally, we identify the limit with the ADM mass.

\noindent By Bartnik's theorem \cite{ch15:Bartnik1986}, under the hypotheses $\tau>\frac{n-2}{2}$ and $R_g\in L^1(M^n)$ the ADM mass is well defined and independent of the asymptotic coordinate chart; applied to the harmonic chart $u$, this yields
\begin{equation}\label{ch15:equation:bartnik-flux-u}
\admfactor\,m_{\mathrm{ADM}}=\lim_{R\to\infty}\int_{\partial B'_R}\sum_{j,l=1}^n\bigl(\partial_j g'_{jl}-\partial_l\operatorname{tr}g'\bigr)\nu^l\,dA=\lim_{R\to\infty}\int_{\partial B'_R}A'_l\nu^l\,dA.
\end{equation}
Combining \eqref{ch15:equation:remainder-flux} and \eqref{ch15:equation:bartnik-flux-u} yields the comparison \eqref{ch15:equation:flux-sharp-comparison} at each radius $R$, and passing to the limit $R\to\infty$ yields \eqref{ch15:equation:sharp-mass-identity}.
\end{proof}
\begin{lemma}\label{ch15:lemma:bochner-harmonic-simplified}
Let $(M^n, g)$ with $n\geq3$ be an asymptotically flat manifold in the sense of Definition \ref{ch15:defn:asymptotically-flat-manifold}, and suppose $u\in C^\infty(M^n)$ satisfies the harmonic equation $\Delta_g u = 0$. Then the Bochner identity
\begin{equation}\label{ch15:equation:bochner-harmonic-simplified-final}
\frac{1}{2}\Delta_g |\nabla_g u|^2 = |\nabla_g^2 u|^2 + \operatorname{Ric}_g(\nabla_g u,\nabla_g u)
\end{equation}
holds globally on $M^n$. If $u=u_\alpha$ is one of the coordinate functions of Lemma \ref{ch15:lemma:harmonic-asymptotic-expansion}, then the following asymptotic decay relations hold as $r\to\infty$ on $M^n\setminus\overline{B_{R_0}}$:
\begin{equation}\label{ch15:equation:grad-vector-exp}
\nabla_g u = e_\alpha + \mathcal{O}\!\left(r^{-\min(\tau,n-1)+\epsilon}\right)
\end{equation}
\begin{equation*}
|\nabla_g u|^2 = 1 + \mathcal{O}\!\left(r^{-\min(\tau,n-1)+\epsilon}\right)
\end{equation*}
\begin{equation}\label{ch15:equation:harmonic-grad-grad-squared-decay}
\big|\nabla_g |\nabla_g u|^2\big| = \mathcal{O}\!\left(r^{-\min(\tau,n-1)-1+\epsilon}\right)
\end{equation}
where $\tau > \frac{n-2}{2}$ denotes the decay exponent of asymptotically flat manifolds, and each asymptotic relation holds for every $\epsilon>0$ by Lemma \ref{ch15:lemma:harmonic-asymptotic-expansion}.
\end{lemma}
\begin{proof}
For the asymptotic calculations, we write $s=\min(\tau,n-1)$. It suffices to prove the asymptotic assertions for $0<\epsilon<s$, since the corresponding bounds for larger $\epsilon$ follow immediately. Since $u$ satisfies the harmonic condition $\Delta_g u = 0$, we obtain
\begin{equation*}
\nabla_g\big(\Delta_g u\big) = 0.
\end{equation*}
Taking the Riemannian inner product of both sides with $\nabla_g u$ yields
\begin{equation}\label{ch15:equation:cross-term-vanish-pointwise}
\langle \nabla_g u,\nabla_g \Delta_g u \rangle = 0.
\end{equation}
For the additional asymptotic assertions, we take $u=u_\alpha$ to be one of the constructed coordinate functions. Lemma \ref{ch15:lemma:harmonic-asymptotic-expansion} yields the decomposition
\begin{equation}\label{ch15:equation:harmonic-expansion}
u = x_\alpha + w_\alpha, \quad w_\alpha = \mathcal{O}\!\left(r^{1-s+\epsilon}\right),\quad r\to\infty,\ p\in M^n\setminus\overline{B_{R_0}}.
\end{equation}
Lemma \ref{ch15:lemma:harmonic-asymptotic-expansion} also controls the covariant derivative. In the asymptotic chart this yields the Euclidean partial-derivative estimate
\begin{equation}\label{ch15:equation:partial-w-decay}
\partial_i w_\alpha = \mathcal{O}\!\left(r^{-s+\epsilon}\right),\quad r\to\infty,\ p\in M^n\setminus\overline{B_{R_0}}.
\end{equation}
This yields
\begin{equation}\label{ch15:equation:partial-u-expansion}
\partial_i u = \delta_{i\alpha} + \partial_i w_\alpha.
\end{equation}
By Definition \ref{ch15:defn:asymptotically-flat-manifold}, the metric and its inverse satisfy the standard asymptotic expansion
\begin{equation}\label{ch15:equation:metric-asymptotic}
g_{ij} = \delta_{ij} + \mathcal{O}(r^{-\tau}), \quad g^{ij} = \delta^{ij} + \mathcal{O}(r^{-\tau}),\quad r\to\infty,\ p\in M^n\setminus\overline{B_{R_0}}.
\end{equation}
Contracting \eqref{ch15:equation:partial-u-expansion} with the inverse metric yields the vector expansion
\begin{equation*}
\nabla_g u=e_\alpha+\mathcal{O}\bigl(r^{-s+\epsilon}\bigr)+\mathcal{O}(r^{-\tau})
=e_\alpha+\mathcal{O}\bigl(r^{-s+\epsilon}\bigr),
\end{equation*}
which is \eqref{ch15:equation:grad-vector-exp}. The squared Riemannian gradient norm is defined via tensor contraction
\begin{equation*}
|\nabla_g u|^2 = g^{ij} \partial_i u \partial_j u.
\end{equation*}
Substituting \eqref{ch15:equation:metric-asymptotic} and \eqref{ch15:equation:partial-u-expansion} into the contraction formula and expanding every term yields
\begin{align}\label{ch15:equation:tensor-expand-grad}
|\nabla_g u|^2
&= \big(\delta^{ij}+\mathcal{O}(r^{-\tau})\big)\big(\delta_{i\alpha}+\partial_i w_\alpha\big)\big(\delta_{j\alpha}+\partial_j w_\alpha\big) \\
&= \delta^{ij}\delta_{i\alpha}\delta_{j\alpha}
+ \delta^{ij}\delta_{i\alpha}\partial_j w_\alpha
+ \delta^{ij}\delta_{j\alpha}\partial_i w_\alpha
+ \delta^{ij}\partial_i w_\alpha\partial_j w_\alpha \notag\\
&\quad+\mathcal{O}(r^{-\tau})\bigl(1+|\partial w_\alpha|+|\partial w_\alpha|^2\bigr).
\end{align}
Evaluating the Kronecker contraction yields
\begin{equation*}
\delta^{ij}\delta_{i\alpha}\delta_{j\alpha} = 1.
\end{equation*}
By \eqref{ch15:equation:partial-w-decay}, the linear terms are $\mathcal{O}\big(r^{-s+\epsilon}\big)$ and the quadratic term is $\mathcal{O}\big(r^{-2s+2\epsilon}\big)$. All terms containing the metric perturbation are also absorbed because $s\le\tau$. Consequently, the squared gradient satisfies
\begin{equation*}
|\nabla_g u|^2 = 1 + \mathcal{O}\!\left(r^{-s+\epsilon}\right),\quad r\to\infty,\ p\in M^n\setminus\overline{B_{R_0}}.
\end{equation*}
Next, we compute the covariant derivative of the squared gradient.
For any smooth function $f\in C^\infty(M^n)$, direct tensor computation yields
\begin{equation*}
\nabla_g \big(\langle\nabla_g f,\nabla_g f\rangle\big) = 2\nabla_g^2 f(\nabla_g f,\,\cdot\,).
\end{equation*}
Setting $f=u$ yields
\begin{equation*}
\nabla_g|\nabla_g u|^2 = 2\nabla_g^2 u(\cdot,\nabla_g u).
\end{equation*}
The Hessian of the coordinate part is purely a connection term. Since the Christoffel symbols satisfy $\Gamma^i_{jk}=\mathcal{O}(r^{-\tau-1})$ by Definition \ref{ch15:defn:asymptotically-flat-manifold}, we have
\begin{equation*}
\nabla_g^2 x_\alpha = -\Gamma^\alpha_{jk}\,dx^j\otimes dx^k = \mathcal{O}\big(r^{-\tau-1}\big),
\end{equation*}
while Lemma \ref{ch15:lemma:harmonic-asymptotic-expansion} yields $\nabla_g^2 w_\alpha = \mathcal{O}\big(r^{-s-1+\epsilon}\big)$. The Christoffel contribution $\mathcal{O}(r^{-\tau-1})$ is absorbed since $s\le\tau$; combining them yields
\begin{equation}\label{ch15:equation:hessian-decay}
\nabla_g^2 u = \mathcal{O}\big(r^{-s-1+\epsilon}\big),\quad r\to\infty,\ p\in M^n\setminus\overline{B_{R_0}}.
\end{equation}
The squared-gradient expansion just proved yields $|\nabla_g u|=1+o(1)$. In particular, the pointwise bound holds:
\begin{equation}\label{ch15:equation:grad-u-decay}
|\nabla_g u| = \mathcal{O}(1).
\end{equation}
For bilinear tensor forms, the pointwise estimate $|T(v,w)| \leq \|T\|_{C^0}\cdot|v|\cdot|w|$ holds.
Substituting the asymptotic order of $\nabla_g^2 u$ and the boundedness of $\nabla_g u$ yields
\begin{equation*}
\big|\nabla_g |\nabla_g u|^2\big| = \mathcal{O}\!\left(r^{-s-1+\epsilon}\right),\quad r\to\infty,\ p\in M^n\setminus\overline{B_{R_0}}.
\end{equation*}
It remains to verify the simplified Bochner identity.
From Lemma \ref{ch15:lemma:bochner-formula}, the general Bochner formula reads
\begin{equation}\label{ch15:equation:bochner-general}
\frac{1}{2}\Delta_g |\nabla_g u|^2 = |\nabla_g^2 u|^2 + \operatorname{Ric}_g(\nabla_g u,\nabla_g u) + \langle \nabla_g u,\nabla_g \Delta_g u \rangle.
\end{equation}
Substituting \eqref{ch15:equation:cross-term-vanish-pointwise} into the general formula makes the inner product cross term vanish, which recovers \eqref{ch15:equation:bochner-harmonic-simplified-final}.

\end{proof}
\begin{remark}\label{ch15:remark:bochner-harmonic}
The cross term in \eqref{ch15:equation:bochner-general} vanishes pointwise by the harmonic property of $u$. All asymptotic exponents in \eqref{ch15:equation:grad-vector-exp}--\eqref{ch15:equation:harmonic-grad-grad-squared-decay} are stated in the sense of Lemma \ref{ch15:lemma:harmonic-asymptotic-expansion}, and the Hessian order \eqref{ch15:equation:hessian-decay} includes the Christoffel symbol contribution of the coordinate part.
\end{remark}
\subsection{Raw Flux Decay and the Sharp Harmonic-Gauge Formula}
\label{ch15:subsection:mass-functional-variational}
The raw ADM-flux estimate and the mass representation have distinct roles in the subsequent argument. The sharp formulation uses the global harmonic functions from Subsection \ref{ch15:subsection:harmonic-sequence-convergence}; the raw calculation records the direct flux decay and its shape-operator cancellation.
\begin{lemma}\label{ch15:lemma:adm-integral-transform-raw}
Let $(M^n,g)$ with $n\ge3$ be an asymptotically flat manifold in the sense of Definition \ref{ch15:defn:asymptotically-flat-manifold}, whose decay exponent satisfies $\tau>\frac{n-2}{2}$. Let $\nu^i = x^i/R$ denote the components of the outward unit normal vector of the coordinate sphere $\partial B_R$, and let $u_i$ be global harmonic functions from Lemma \ref{ch15:lemma:harmonic-asymptotic-expansion} with the asymptotic expansion $u_i=x_i+\mathcal{O}(r^{1-\min(\tau,n-1)+\epsilon})$. Denote by $\partial_\nu f=\nu^i\partial_i f$ the directional derivative along this Euclidean radial vector field, which need not be $g$-unit. Then the raw ADM flux satisfies the following decay identity:
\begin{equation}\label{ch15:equation:adm-integral-transform}
\begin{aligned}
\int_{\partial B_R}&\sum_{i,j=1}^n\big(\partial_j g_{ij}-\partial_i g_{jj}\big)\nu^i dA\\
&=\sum_{i=1}^n\int_{\partial B_R}\Big(\partial_\nu |\nabla_g u_i|^2
-2\big\langle\nabla_g u_i,\nabla_g(\partial_\nu u_i)\big\rangle\\
&\quad+2\big\langle\nabla_g u_i,\nabla_{\nabla_g u_i}\nu\big\rangle\Big)dA+\mathcal{O}\big(R^{-(\tau+2-n)}\big),\quad R\to\infty.
\end{aligned}
\end{equation}
\end{lemma}
\begin{remark}\label{ch15:remark:raw-flux-cancellation}
The right-hand integrand vanishes pointwise by the exact cancellation $F_{2,i}+2S_i\equiv0$. Consequently, the formula reduces to $\int_{\partial B_R}F_1\,dA=O(R^{n-\tau-2})$, expressing the raw flux decay together with the shape-operator cancellation.
\end{remark}
\begin{proof}
The covariant Leibniz rule for directional derivatives of Riemannian inner products is the starting point for the flux computation. For arbitrary smooth vector fields $X,Y$ on $M^n$, the directional derivative along the outward normal $\nu$ satisfies
\begin{equation}\label{ch15:equation:leibniz-inner-base}
\partial_\nu \langle X,Y \rangle = \langle \nabla_\nu X,Y \rangle + \langle X,\nabla_\nu Y \rangle.
\end{equation}
Set $X=Y=\nabla_g u_i$ in \eqref{ch15:equation:leibniz-inner-base}. Since the Riemannian inner product is symmetric, substitution yields
\begin{equation}\label{ch15:equation:norm-deriv-inner}
\partial_\nu \langle \nabla_g u_i,\nabla_g u_i\rangle
= \langle \nabla_\nu \nabla_g u_i,\nabla_g u_i\rangle
+ \langle \nabla_g u_i,\nabla_\nu \nabla_g u_i\rangle
= 2\langle \nabla_\nu \nabla_g u_i, \nabla_g u_i\rangle.
\end{equation}
We use the coordinate-free definition of the Hessian:
\begin{equation}\label{ch15:equation:hess-def-adm}
\nabla_g^2 u_i(X,Y) = \nabla_X \nabla_Y u_i - \nabla_{\nabla_X Y} u_i.
\end{equation}
Solving \eqref{ch15:equation:hess-def-adm} for the covariant derivative $\nabla_X\nabla_Y u_i$ yields
\begin{equation*}
\nabla_X\nabla_Y u_i = \nabla_g^2 u_i(X,Y)+\nabla_{\nabla_X Y} u_i.
\end{equation*}
In particular, we have $\langle\nabla_\nu\nabla_g u_i,Y\rangle = \nabla_g^2 u_i(\nu,Y)$ for every tangent vector $Y$.
The outward normal derivative of $u_i$ is $\partial_\nu u_i = \langle\nabla_g u_i,\nu\rangle = \nu^k\partial_k u_i$. Taking the covariant derivative of this product in the coordinate direction $\partial_j$, with the Christoffel symbol terms absorbed into the covariant derivative $\nabla_j\nu^k=\partial_j\nu^k+\Gamma^k_{jl}\nu^l$, yields the component identity
\begin{equation*}
\partial_j\big(\nu^k\partial_k u_i\big) = \nu^k\nabla_j\nabla_k u_i + \big(\nabla_j\nu^k\big)\partial_k u_i,
\end{equation*}
whose coordinate-free form reads
\begin{equation}\label{ch15:equation:cov-split-adm-free}
\nabla_g(\partial_\nu u_i) = \nabla_\nu \nabla_g u_i + (\nabla\nu)^\top \nabla_g u_i,
\end{equation}
Here $(\nabla\nu)^\top$ denotes the transpose of the $(1,1)$-tensor $\nabla\nu$. It is characterized by the identity $\langle(\nabla\nu)^\top X,Y\rangle=\langle X,\nabla_Y\nu\rangle$. The second term on the right-hand side is the shape-operator contribution on the boundary sphere.
Substitution of \eqref{ch15:equation:cov-split-adm-free} into \eqref{ch15:equation:norm-deriv-inner} leads to
\begin{equation}\label{ch15:equation:normal-deriv-decomp}
\begin{aligned}
\partial_\nu|\nabla_g u_i|^2
={}&2\big\langle\nabla_g u_i,\nabla_g(\partial_\nu u_i)\big\rangle\\
&-2\big\langle\nabla_g u_i,\nabla_{\nabla_g u_i}\nu\big\rangle .
\end{aligned}
\end{equation}
Isolating the inner product term in \eqref{ch15:equation:normal-deriv-decomp} yields
\begin{equation}\label{ch15:equation:cross-term-split}
\big\langle\nabla_g u_i,\nabla_g(\partial_\nu u_i)\big\rangle
=\frac12\partial_\nu|\nabla_g u_i|^2
+\big\langle\nabla_g u_i,\nabla_{\nabla_g u_i}\nu\big\rangle.
\end{equation}
Define two pointwise integrands on $\partial B_R$:
\begin{equation}\label{ch15:equation:f1-def}
F_1 = \sum_{i,j=1}^n\big(\partial_j g_{ij}-\partial_i g_{jj}\big)\nu^i,
\end{equation}
\begin{equation}\label{ch15:equation:f2-def}
F_{2,i} = \partial_\nu |\nabla_g u_i|^2 - 2\big\langle\nabla_g u_i,\nabla_g(\partial_\nu u_i)\big\rangle.
\end{equation}
Substitution of \eqref{ch15:equation:cross-term-split} into the expression for $F_{2,i}$ and direct expansion yield the exact pointwise identity
\begin{equation*}
F_{2,i} = -2\big\langle\nabla_g u_i,\nabla_{\nabla_g u_i}\nu\big\rangle.
\end{equation*}
In particular $F_{2,i}$ is of order $\mathcal{O}(r^{-1})$: it contains the shape-operator term of the coordinate sphere and is not of order $\mathcal{O}(r^{-\tau-2})$.
On the coordinate sphere $\partial B_R$ the outward unit normal is $\nu = r^{-1}x^k\partial_k$ up to the metric perturbation, and its covariant differential is the shape operator of the sphere:
\begin{equation}\label{ch15:equation:shape-operator-sphere}
\nabla_j \nu^k = \frac{1}{r}\big(\delta_{jk}-\nu_j\nu_k\big) + \mathcal{O}(r^{-\tau-1}),\quad r\to\infty,
\end{equation}
since $\Gamma^k_{jl}=\mathcal{O}(r^{-\tau-1})$ by Definition \ref{ch15:defn:asymptotically-flat-manifold}. Writing $S_i := \big\langle\nabla_g u_i,\nabla_{\nabla_g u_i}\nu\big\rangle$, contraction with $\nabla_g u_i$ yields
\begin{equation}\label{ch15:equation:second-form-expand}
S_i = \frac{1}{r}\Big(|\nabla_g u_i|^2 - (\partial_\nu u_i)^2\Big) + \mathcal{O}(r^{-\tau-1}),\quad r\to\infty.
\end{equation}
The leading coefficient is the squared norm of the tangential gradient of $u_i$ on the sphere. The mean curvature of the coordinate sphere is
\begin{equation*}
H = \frac{n-1}{r} + \mathcal{O}(r^{-\tau-1}).
\end{equation*}
Since $\nabla_g u_i = e_i + o(1)$ and $\partial_\nu u_i = \nu_i + o(1)$ by Lemma \ref{ch15:lemma:harmonic-asymptotic-expansion}, summing \eqref{ch15:equation:second-form-expand} over $i$ and using $\sum_{i=1}^n\big(1-\nu_i^2\big) = n-1$ yields
\begin{equation*}
\sum_{i=1}^n S_i = \frac{n-1}{r} + o(r^{-1}) + \mathcal{O}(r^{-\tau-1}) = H + o(r^{-1}) + \mathcal{O}(r^{-\tau-1}),
\end{equation*}
hence the leading term of the summed second-fundamental-form contribution is the mean curvature of the coordinate sphere. This $\mathcal{O}(r^{-1})$ main term is exactly the flat-space main term of the cross derivative $\big\langle\nabla_g u_i,\nabla_g(\partial_\nu u_i)\big\rangle$ in \eqref{ch15:equation:cross-term-split}; retaining $2S_i$ next to $F_{2,i}$ cancels it pointwise by the exact identity
\begin{equation}\label{ch15:equation:f2-shape-cancel}
F_{2,i} + 2S_i = 0 \quad\text{on }\partial B_R.
\end{equation}
We next determine the asymptotic order of the ADM integrand. The double summation contracts as
\begin{equation*}
\sum_{i,j=1}^n\big(\partial_j g_{ij}-\partial_i g_{jj}\big)\nu^i = \sum_{i=1}^n\Big(\sum_{j=1}^n\partial_j g_{ij}-\partial_i(\operatorname{tr}\, g)\Big)\nu^i.
\end{equation*}
We use the $\mathcal{O}$-notation of Definition \ref{ch15:defn:asymptotic-o-notation}. By Definition \ref{ch15:defn:asymptotically-flat-manifold}, the metric tensor and its first-order partial derivatives satisfy
\begin{equation}\label{ch15:equation:metric-asymp-expand-adm}
g_{ij}=\delta_{ij}+\mathcal{O}(r^{-\tau}),\quad \partial_k g_{ij}=\mathcal{O}(r^{-\tau-1}).
\end{equation}
The Euclidean Kronecker symbol satisfies $\partial_j\delta_{ij}=0$ and $\partial_i\delta_{jj}=0$, hence the Euclidean part contributes zero to $F_1$. The outward unit normal vector satisfies $\nu^i = \mathcal{O}(1)$. Combining these facts with \eqref{ch15:equation:metric-asymp-expand-adm}, we derive
\begin{equation}\label{ch15:equation:f1-order}
F_1 = \mathcal{O}(r^{-\tau-1}),\quad r\to\infty,\ p\in\partial B_R.
\end{equation}
Combining \eqref{ch15:equation:f2-shape-cancel} and \eqref{ch15:equation:f1-order}, the full difference of the two sides of the target identity satisfies the pointwise order
\begin{equation}\label{ch15:equation:final-point-order}
\begin{aligned}
F_1 - \sum_{i=1}^n\big(F_{2,i} + 2S_i\big)
&=F_1\\
&=\mathcal{O}(r^{-\tau-1}),\qquad r\to\infty,\quad p\in\partial B_R .
\end{aligned}
\end{equation}
We integrate both sides of \eqref{ch15:equation:final-point-order} over the boundary $\partial B_R$. By Remark \ref{ch15:remark:o-equivalence-boundary}, the radii $r$ and $R$ coincide on $\partial B_R$, hence $\mathcal{O}(r^{-\tau-1}) = \mathcal{O}(R^{-\tau-1})$. The surface element of the coordinate sphere $\partial B_R$ satisfies $dA = \mathcal{O}(R^{n-1})$ for large $R$. We compute the integral of the asymptotic term
\begin{equation}\label{ch15:equation:integral-order-transform}
\begin{aligned}
\int_{\partial B_R} \Big(F_1-\sum_{i=1}^n\big(F_{2,i}+2S_i\big)\Big) dA
&= \mathcal{O}\big(R^{n-1}\cdot R^{-\tau-1}\big) \\
&= \mathcal{O}\big(R^{n-\tau-2}\big) = \mathcal{O}\big(R^{-(\tau+2-n)}\big),\quad R\to\infty.
\end{aligned}
\end{equation}
By \eqref{ch15:equation:f2-shape-cancel} the sum over $i$ of the integrand $F_{2,i}+2S_i$ vanishes pointwise, and substituting the definitions \eqref{ch15:equation:f1-def} and \eqref{ch15:equation:f2-def} into \eqref{ch15:equation:integral-order-transform} recovers the target identity \eqref{ch15:equation:adm-integral-transform}.
\end{proof}
\begin{remark}\label{ch15:remark:tau-stronger-tradeoff}
The raw decay \eqref{ch15:equation:adm-integral-transform} follows directly from the pointwise ADM-integrand estimate and the exact shape cancellation. Its remainder $\mathcal{O}\big(R^{\,n-\tau-2}\big)$ comes from the pointwise bound $\mathcal{O}(r^{-\tau-1})$ on the ADM integrand, while the $\mathcal{O}(r^{-1})$ shape-operator terms cancel by \eqref{ch15:equation:f2-shape-cancel}. Lemma \ref{ch15:lemma:sharp-mass-identity} uses the harmonic coordinate condition \eqref{ch15:equation:harmonic-coordinate-condition} to obtain the flux remainder $\mathcal{O}\big(R^{\,n-2\min(\tau,n-1)-2+2\epsilon}\bigr)$, which tends to zero for sufficiently small $\epsilon$ throughout the range $\tau>(n-2)/2$.
\end{remark}
\begin{proposition}\label{ch15:proposition:adm-mass-harmonic-equivalence}
Let $M^n$ be an $n$-dimensional asymptotically flat manifold in the sense of Definition \ref{ch15:defn:asymptotically-flat-manifold} with decay exponent $\tau>\frac{n-2}{2}$, and let $u_i$ be the global harmonic functions of Lemma \ref{ch15:lemma:harmonic-asymptotic-expansion}. The ADM mass and the raw ADM flux satisfy the following formulas:
\begin{itemize}
    \item[(i)] The sharp harmonic-coordinate form for all $n\geq3$
    \begin{equation}\label{ch15:equation:adm-mass-harmonic-equivalence}
    \admfactor\,m_{\mathrm{ADM}} = \lim_{R\to\infty}\frac12\int_{\partial B'_R}\partial_\nu\Bigl(\sum_{i=1}^n|\nabla_g u_i|^2\Bigr) dA,
    \end{equation}
    where $B'_R$ is the coordinate ball of the harmonic chart from Lemma \ref{ch15:lemma:harmonic-coordinate-chart}, and $\partial_\nu$ denotes the outward $g$-unit normal derivative of $\partial B'_R$.
    \item[(ii)] The raw flux-decay identity in the original asymptotic chart
    \begin{equation}\label{ch15:equation:adm-mass-original-chart}
    \begin{aligned}
    \int_{\partial B_R}&\sum_{i,j=1}^n\big(\partial_j g_{ij}-\partial_i g_{jj}\big)\nu^i dA\\
    &=\sum_{i=1}^n\int_{\partial B_R}\Big(\partial_\nu |\nabla_g u_i|^2
    - 2\langle \nabla_g u_i, \nabla_g (\partial_\nu u_i) \rangle\\
    &\quad+ 2\langle \nabla_g u_i, \nabla_{\nabla_g u_i}\nu\rangle \Big)dA + \mathcal{O}\big(R^{\,n-\tau-2}\big),\quad R\to\infty,
    \end{aligned}
    \end{equation}
    where $\partial_\nu = \langle \nabla_g, \nu \rangle$ denotes the outward normal derivative, and $\nu^i = x^i/R$ follows the convention of Definition \ref{ch15:defn:adm-mass}. The displayed remainder tends to zero directly when $\tau>n-2$.
    \item[(iii)] For every $n\geq3$, the cross derivative term admits the pointwise decomposition
    \begin{equation}\label{ch15:equation:cross-term-decomp-general}
    \big\langle\nabla_g u_i,\nabla_g(\partial_\nu u_i)\big\rangle
    = \nabla_g^2 u_i(\nu,\nabla_g u_i) + \frac{1}{r}\Big(|\nabla_g u_i|^2-(\partial_\nu u_i)^2\Big) + \mathcal{O}(r^{-\tau-1}),
    \end{equation}
\end{itemize}
\end{proposition}
\begin{remark}\label{ch15:remark:raw-flux-consistency}
Item (ii) is the raw decay estimate obtained from Lemma \ref{ch15:lemma:adm-integral-transform-raw} and the pointwise cancellation \eqref{ch15:equation:f2-shape-cancel}. In item (iii), the $\mathcal O(r^{-1})$ tangential term is cancelled by the second-fundamental-form contribution retained in \eqref{ch15:equation:adm-mass-original-chart}. For item (i), Lemma \ref{ch15:lemma:sharp-mass-identity} provides the quantitative comparison between the sharp flux and $F(R)$:
\begin{equation*}
\mathcal O(R^{n-2\min(\tau,n-1)-2+2\epsilon}),
\end{equation*}
This difference tends to zero for sufficiently small $\epsilon$, while $F(R)\to\admfactor\,m_{\mathrm{ADM}}$ by Bartnik's coordinate invariance \cite{ch15:Bartnik1986}. The mass formula in item (i) enters the subsequent Bochner arguments.
\end{remark}
\begin{proof}
Conclusion (i) is Lemma \ref{ch15:lemma:sharp-mass-identity}, and conclusion (ii) is the raw decay estimate of Lemma \ref{ch15:lemma:adm-integral-transform-raw}, valid throughout the Bartnik range $\tau>\frac{n-2}{2}$.
It remains to verify (iii). Substituting the shape-operator expansion \eqref{ch15:equation:shape-operator-sphere} into the rearrangement \eqref{ch15:equation:cross-term-split}, and using $\langle\nabla_\nu\nabla_g u_i,\nabla_g u_i\rangle=\nabla_g^2 u_i(\nu,\nabla_g u_i)=\frac12\partial_\nu|\nabla_g u_i|^2$, yields the decomposition
\begin{equation}\label{ch15:equation:cross-term-decomp-proof}
\begin{aligned}
\big\langle\nabla_g u_i,\nabla_g(\partial_\nu u_i)\big\rangle
={}&\nabla_g^2 u_i(\nu,\nabla_g u_i) + \mathcal{O}(r^{-\tau-1})\\
&+\frac{1}{r}\Big(|\nabla_g u_i|^2-(\partial_\nu u_i)^2\Big),
\end{aligned}
\end{equation}
which is \eqref{ch15:equation:cross-term-decomp-general}. The two terms on the right-hand side have distinct orders: by \eqref{ch15:equation:hessian-decay} and \eqref{ch15:equation:grad-u-decay}:
\begin{equation*}
\nabla_g^2 u_i(\nu,\nabla_g u_i) = \mathcal{O}\big(r^{-\min(\tau,n-1)-1+\epsilon}\big),
\end{equation*}
while the tangential term $r^{-1}\big(|\nabla_g u_i|^2-(\partial_\nu u_i)^2\big)$ is of order $\mathcal{O}(r^{-1})$ and does not by itself produce a vanishing boundary integral. However, in the combination appearing in \eqref{ch15:equation:adm-mass-original-chart} it is cancelled term by term. Indeed, \eqref{ch15:equation:cross-term-decomp-proof} and \eqref{ch15:equation:second-form-expand} give
\begin{equation*}
-2\big\langle\nabla_g u_i,\nabla_g(\partial_\nu u_i)\big\rangle + 2S_i
= -2\nabla_g^2 u_i(\nu,\nabla_g u_i) + \mathcal{O}(r^{-\tau-1})
= -\partial_\nu|\nabla_g u_i|^2 + \mathcal{O}(r^{-\tau-1}).
\end{equation*}
This verifies (iii) and completes the proof.
\end{proof}
\begin{remark}\label{ch15:remark:adm-equivalence-range}
The formulas (i)--(iii) are stated throughout the Bartnik range $\tau>\frac{n-2}{2}$, with $R_g\in L^1(M^n)$ included in Definition \ref{ch15:defn:asymptotically-flat-manifold} \cite{ch15:Bartnik1986}. The improvement over the raw decay estimate (ii) comes from the exact harmonic coordinate condition \eqref{ch15:equation:harmonic-coordinate-condition}: in the $u$-coordinates the ADM integrand coincides with $-\frac12\partial_l\operatorname{tr}h'$ up to a quadratic error $\mathcal{O}(r^{-2\min(\tau,n-1)-1+2\epsilon})$, and $-\frac12\partial_\nu\operatorname{tr}h'$ is precisely half the normal derivative of $\sum_i|\nabla_g u_i|^2$, which yields the sharp remainder $\mathcal{O}\big(R^{\,n-2\min(\tau,n-1)-2+2\epsilon}\bigr)$ in (i).
\end{remark}
\section{A Unified Mass Identity and the Ricci Positive Mass Theorem}
\label{ch15:section:proof-adm-nonnegativity}
The first mass--Bochner identity holds without a curvature sign assumption. It yields the Ricci positive mass theorem and also enters the scalar and singular arguments below.
\medskip
\noindent\textit{Truncation identities.}
The exact identity \eqref{ch15:equation:adm-mass-harmonic-equivalence} identifies the boundary flux directly. The exponential cutoff $\varphi_R$ with $\beta=R^3$ is also used in the construction of Proposition \ref{ch15:proposition:modified-harmonic-existence} (Case 1). We put $s=\min(\tau,n-1)$ for the remainder of this derivation. Its boundary behavior is as follows: on $\partial B_R$ one has $\lambda=1$ and $d_g=r-2R_0\ge cR$ for large $R$, hence $R^3d_g^2\ge c^2R^5$ and
\begin{equation}\label{ch15:equation:truncation-boundary-asymp}
\varphi_R\big|_{\partial B_R}=1-R^{-3}+\mathcal{O}\big(R^{-3}e^{-c^2R^5}\big),\quad R\to\infty.
\end{equation}
The truncated integration-by-parts identity underlying the later sections reads: multiplying \eqref{ch15:equation:bochner-harmonic-simplified-final} by $\varphi_R^2$ and applying the divergence theorem on $B_R$ yields
\begin{equation}\label{ch15:equation:integration-parts-bochner}
\begin{aligned}
\frac{1}{2}\int_{B_R}\varphi_R^2\Delta_g|\nabla_g u_i|^2 dV_g
&= \frac{1}{2}\int_{\partial B_R}\varphi_R^2\partial_\nu|\nabla_g u_i|^2 dA \\
&\quad - \int_{B_R}\varphi_R\big\langle\nabla_g\varphi_R,\nabla_g|\nabla_g u_i|^2\big\rangle dV_g.
\end{aligned}
\end{equation}
The truncation cross term tends to zero throughout the Bartnik range. Lemma \ref{ch15:lemma:truncation-gradient-integral} yields $\|\nabla_g\varphi_R\|_{L^2(M^n)}=\mathcal{O}(R^{-9/4})$. In addition, \eqref{ch15:equation:harmonic-grad-grad-squared-decay} yields $\big|\nabla_g|\nabla_g u_i|^2\big|=\mathcal{O}(r^{-s-1+\epsilon})$. Choose $0<\epsilon<s-\frac{n-2}{2}$. Then $n-2s-2+2\epsilon<0$, and the gradient belongs to $L^2(M^n)$ because
\begin{equation*}
\int_{M^n}\big|\nabla_g|\nabla_g u_i|^2\big|^2\,dV_g
\le C+C\int_{R_0}^{\infty}r^{\,n-2s-3+2\epsilon}\,dr<\infty .
\end{equation*}
Applying the Cauchy--Schwarz inequality therefore yields
\begin{equation}\label{ch15:equation:integral-decay-estimate}
\begin{aligned}
\left|\int_{B_R}\varphi_R\big\langle\nabla_g\varphi_R,\nabla_g|\nabla_g u_i|^2\big\rangle dV_g\right|
&\le \|\nabla_g\varphi_R\|_{L^2(M^n)}\,\big\|\nabla_g|\nabla_g u_i|^2\big\|_{L^2(M^n)}\\
&=\mathcal{O}\big(R^{-\frac94}\big).
\end{aligned}
\end{equation}
Consequently, the cutoff cross term satisfies
\begin{equation*}
\lim_{R\to\infty}\int_{B_R}\varphi_R\big\langle\nabla_g\varphi_R,\nabla_g|\nabla_g u_i|^2\big\rangle dV_g = 0.
\end{equation*}

\label{ch15:subsection:master-mass-identity}

Let $(M^n, g)$ be an $n$-dimensional asymptotically flat manifold with $n\geq3$ in the sense of Definition \ref{ch15:defn:asymptotically-flat-manifold}, with decay exponent $\tau>\frac{n-2}{2}$. We first derive the trace and flux identities without any sign assumption on the scalar curvature; sign conditions will be imposed only in the subsequent corollaries.
Let $u_i\in C^\infty(M^n)$ be the global harmonic functions of Lemma \ref{ch15:lemma:harmonic-asymptotic-expansion}. By Lemma \ref{ch15:lemma:harmonic-asymptotic-expansion}, these harmonic functions satisfy the decomposition and asymptotic estimates
\begin{equation}\label{ch15:equation:harmonic-scalar-final}
\begin{aligned}
u_i &= x_i + w_i,\qquad \Delta_g u_i = 0,\\
w_i &= \mathcal{O}\!\left(r^{1-\min(\tau,n-1)+\epsilon}\right),\\
\nabla_g u_i &= e_i + \mathcal{O}\!\left(r^{-\min(\tau,n-1)+\epsilon}\right)
\end{aligned}
\end{equation}
as $r\to\infty$ for every $\epsilon>0$, where $\{e_i\}_{i=1}^n$ denotes the standard Euclidean orthonormal frame of the asymptotic chart and $\tau>\frac{n-2}{2}$ is the decay exponent of Definition \ref{ch15:defn:asymptotically-flat-manifold}.
Summing the Bochner formula of Lemma \ref{ch15:lemma:bochner-formula} over $i=1,\dots,n$ yields
\begin{equation}\label{ch15:equation:bochner-scalar-final}
\frac{1}{2}\Delta_g \sum_{i=1}^n |\nabla_g u_i|^2 = \sum_{i=1}^n |\nabla_g^2 u_i|^2 + \sum_{i=1}^n \operatorname{Ric}_g(\nabla_g u_i, \nabla_g u_i).
\end{equation}
We put $s=\min(\tau,n-1)$ and write $E_i=\nabla_g u_i-e_i$. In the asymptotic chart, the exact decomposition
\begin{equation*}
E_i=(g^{k\ell}-\delta^{k\ell})\delta_{\ell i}\,\partial_k+g^{k\ell}(\partial_\ell w_i)\,\partial_k
\end{equation*}
and Lemma \ref{ch15:lemma:harmonic-asymptotic-expansion} give $E_i=\mathcal{O}(r^{-s+\epsilon})$, with the understanding of Remark \ref{ch15:remark:tau-prime-convention}. We expand the summed Ricci quadratic form using this error term. For each index $i$:
\begin{equation}\label{ch15:equation:ricci-sum-expansion-scalar}
\operatorname{Ric}_g(\nabla_g u_i, \nabla_g u_i) = \operatorname{Ric}_g(e_i, e_i) + 2\operatorname{Ric}_g(e_i, E_i) + \operatorname{Ric}_g(E_i, E_i).
\end{equation}
The frame $\{e_i\}$ is Euclidean orthonormal, not $g$-orthonormal. Consequently, the trace identity
\begin{equation*}
\sum_{i=1}^n\operatorname{Ric}_g(e_i,e_i)=R_g
\end{equation*}
does not apply. We define the remainder directly by
\begin{equation}\label{ch15:equation:ric-trace-scalar-final}
\Theta := \sum_{i=1}^n \operatorname{Ric}_g(\nabla_g u_i, \nabla_g u_i) - R_g,
\end{equation}
such that $\sum_{i=1}^n \operatorname{Ric}_g(\nabla_g u_i, \nabla_g u_i) = R_g + \Theta$ holds by definition. Writing $R_g=g^{ij}\operatorname{Ric}_{ij}$ and summing \eqref{ch15:equation:ricci-sum-expansion-scalar}, we obtain
\begin{equation*}
\Theta=\sum_{i,j=1}^n(\delta^{ij}-g^{ij})\operatorname{Ric}_{ij}+2\sum_{i=1}^n\operatorname{Ric}_g(e_i,E_i)+\sum_{i=1}^n\operatorname{Ric}_g(E_i,E_i).
\end{equation*}
We combine the decay estimate $|\operatorname{Ric}_g|=\mathcal{O}(r^{-\tau-2})$ with the inverse-metric bound $g^{ij}-\delta^{ij}=\mathcal{O}(r^{-\tau})$ and the harmonic-correction bound $|\nabla_g w_i|=\mathcal{O}(r^{-s+\epsilon})$. These estimates show that the three groups of terms admit the bounds
\begin{equation*}
\begin{aligned}
\sum_{i,j=1}^n(\delta^{ij}-g^{ij})\operatorname{Ric}_{ij}
&=\mathcal{O}(r^{-2\tau-2}),\\
2\sum_{i=1}^n\operatorname{Ric}_g(e_i,E_i)
&=\mathcal{O}(r^{-2\tau-2})+\mathcal{O}(r^{-\tau-s-2+\epsilon}),\\
\sum_{i=1}^n\operatorname{Ric}_g(E_i,E_i)
&=\mathcal{O}(r^{-\tau-2s-2+2\epsilon}).
\end{aligned}
\end{equation*}
Here the inverse-metric part of $E_i$ is included in the first bound on the linear terms. Because $\tau\geq s$ and $\epsilon$ may be chosen smaller than $s$, these estimates yield the unified envelope
\begin{equation}\label{ch15:equation:remainder-decay-scalar}
\Theta = \mathcal{O}\bigl(r^{-\tau-\min(\tau,n-1)-2+\epsilon}\bigr)
\end{equation}
as $r \to \infty$, with $\tau > \frac{n-2}{2}$ from the definition of asymptotically flat manifolds; the order is understood at any $\tau'\in\bigl(\frac{n-2}{2},\min(\tau,n-1)\bigr)$ per Remark \ref{ch15:remark:tau-prime-convention}.
When imposed below, the integral sign condition on the remainder is written as
\begin{equation}\label{ch15:equation:theta-integral-nonnegative}
\int_{M^n}\Theta\,dV_g\geq0.
\end{equation}
The remainder is integrable independently of this sign condition. Indeed, \eqref{ch15:equation:remainder-decay-scalar} and the volume element estimate on the asymptotic end give
\begin{equation}\label{ch15:equation:theta-integrability-check}
\int_{M^n}|\Theta|\,dV_g\leq C+C\int_{R_0}^{\infty}r^{\,n-3-\tau-\min(\tau,n-1)+\epsilon}\,dr,
\end{equation}
where the first constant absorbs the compact-core contribution. The integral converges whenever $\epsilon<\tau+\min(\tau,n-1)-(n-2)$. Since $0\leq\varphi_R\leq1$ and $\varphi_R\to1$ pointwise, dominated convergence also yields
\begin{equation}\label{ch15:equation:theta-term-dct-limit}
\lim_{R\to\infty}\int_{M^n}\varphi_R^2\Theta\,dV_g=\int_{M^n}\Theta\,dV_g.
\end{equation}

\begin{proposition}\label{ch15:proposition:truncated-flux-volume-limit}
Let $(M^n,g)$ be an $n\geq3$-dimensional asymptotically flat manifold with decay exponent $\tau>\frac{n-2}{2}$. Let $u_i$ be the global harmonic functions of Lemma \ref{ch15:lemma:harmonic-asymptotic-expansion}, and let $\Theta$ be the remainder of \eqref{ch15:equation:ric-trace-scalar-final}. For the exponential cutoff $\varphi_R$ with $\beta=R^3$ and regular harmonic-coordinate balls $B'_R$, define
\begin{equation*}
\begin{aligned}
a_R&:=\int_{B'_R}\varphi_R^2\sum_{i=1}^n|\nabla_g^2u_i|^2\,dV_g,\\
b_R&:=\int_{B'_R}\varphi_R^2R_g\,dV_g,
\qquad
c_R:=\int_{B'_R}\varphi_R^2\Theta\,dV_g .
\end{aligned}
\end{equation*}
Then the limit on the right-hand side exists and is finite, and
\begin{equation}\label{ch15:equation:truncated-flux-volume-limit}
\admfactor\,m_{\mathrm{ADM}}=\lim_{R\to\infty}(a_R+b_R+c_R).
\end{equation}
This identity uses no sign assumption on $R_g$ or $\Theta$.
\end{proposition}
\begin{proof}
We start from the summed Bochner identity \eqref{ch15:equation:bochner-scalar-final} for our global harmonic functions $u_i$ from Lemma \ref{ch15:lemma:harmonic-asymptotic-expansion}, together with the trace decomposition \eqref{ch15:equation:ric-trace-scalar-final} of the summed Ricci quadratic form.
Let $\varphi_R$ be the exponential cutoff function defined in Lemma \ref{ch15:lemma:truncation-gradient-integral}, and let $B'_R$ be the coordinate ball of the harmonic chart from Lemma \ref{ch15:lemma:harmonic-coordinate-chart}. Multiply both sides of \eqref{ch15:equation:bochner-scalar-final} by $\varphi_R^2$ and integrate over the coordinate ball $B'_R \subset M^n$ of radius $R$, for regular values $R^2$ of $|u|^2$, which are dense by Sard's theorem. This yields
\begin{equation}\label{ch15:equation:truncated-bochner-integral-scalar}
\frac{1}{2} \int_{B'_R} \varphi_R^2 \Delta_g \sum_{i=1}^n |\nabla_g u_i|^2 \, dV_g = \int_{B'_R} \varphi_R^2 \left( \sum_{i=1}^n |\nabla_g^2 u_i|^2 + \sum_{i=1}^n \operatorname{Ric}_g(\nabla_g u_i, \nabla_g u_i) \right) dV_g.
\end{equation}
We apply the Riemannian divergence theorem to the left-hand side of \eqref{ch15:equation:truncated-bochner-integral-scalar}. For any smooth functions $f$ and $h$ on a compact domain with smooth boundary, the integration by parts formula
\begin{equation}\label{ch15:equation:integration-by-parts-general}
\int_\Omega h \Delta_g f \, dV_g = \int_{\partial \Omega} h \partial_\nu f \, dA - \int_\Omega \langle \nabla_g h, \nabla_g f \rangle dV_g
\end{equation}
holds, where $\nu$ denotes the outward $g$-unit normal vector field on $\partial \Omega$. Set $h = \varphi_R^2$ and $f = \sum_{i=1}^n |\nabla_g u_i|^2$ in \eqref{ch15:equation:integration-by-parts-general}. Direct computation of the gradient of $h$ yields
\begin{equation*}
\nabla_g \varphi_R^2 = 2 \varphi_R \nabla_g \varphi_R.
\end{equation*}
Substituting into \eqref{ch15:equation:integration-by-parts-general} yields
\begin{equation}\label{ch15:equation:integration-by-parts-bochner-scalar}
\begin{aligned}
\int_{B'_R} \varphi_R^2 \Delta_g \sum_{i=1}^n |\nabla_g u_i|^2 \, dV_g
&= \int_{\partial B'_R} \varphi_R^2 \partial_\nu \sum_{i=1}^n |\nabla_g u_i|^2 \, dA \\
&\quad - 2 \int_{B'_R} \varphi_R \left\langle \nabla_g \varphi_R, \nabla_g \sum_{i=1}^n |\nabla_g u_i|^2 \right\rangle dV_g.
\end{aligned}
\end{equation}
This is the summed form of \eqref{ch15:equation:integration-parts-bochner} in the truncation identities above; the boundary integral retains the factor $\varphi_R^2$, and the difference between this factor and $1$ on $\partial B'_R$ is $\mathcal{O}(R^{-3})$ by the boundary estimate below.
By construction, the cutoff function satisfies $\varphi_R \equiv 1$ on the fixed compact core $K$ of Definition \ref{ch15:defn:exponential-truncation}, and on the region $d_g \geq cR$ it approaches $1-R^{-3}$ with a super-exponentially small error. Since $|u|\sim r$ on the end and $d_g \geq cr$ outside the core, the boundary $\partial B'_R = \{|u|=R\}$ lies in the region $d_g \geq cR$ for large $R$, hence the restriction of $\varphi_R$ to $\partial B'_R$ satisfies
\begin{equation}\label{ch15:equation:truncation-boundary-value}
\varphi_R \big|_{\partial B'_R} = 1 - R^{-3} + \mathcal{O}\big(R^{-3} e^{-c^2 R^5}\big)
\end{equation}
for some constant $c > 0$, cf. \eqref{ch15:equation:truncation-boundary-asymp}. Substituting \eqref{ch15:equation:truncation-boundary-value} into the boundary integral in \eqref{ch15:equation:integration-by-parts-bochner-scalar}, we find that the boundary factor differs from $1$ by $\mathcal{O}(R^{-3})$, while the flux stays bounded: the pointwise bounds $|\partial_\nu \sum_{i=1}^n |\nabla_g u_i|^2| = \mathcal{O}(r^{-\min(\tau,n-1)-1+\epsilon})$ and $dA = \mathcal{O}(R^{n-1})$ give the raw estimate $\int_{\partial B'_R} \partial_\nu \sum_{i=1}^n |\nabla_g u_i|^2 \, dA = \mathcal{O}(R^{n-\min(\tau,n-1)-2+\epsilon})$, and the exact cancellation in harmonic coordinates underlying Proposition \ref{ch15:proposition:adm-mass-harmonic-equivalence} yields convergence of the flux as $R \to \infty$ by \eqref{ch15:equation:flux-sharp-comparison}; consequently the flux is bounded uniformly in $R$. Multiplying the bounded flux by the $\mathcal{O}(R^{-3})$ boundary factor difference yields a vanishing error. Therefore, we obtain
\begin{equation}\label{ch15:equation:boundary-integral-limit-scalar}
\lim_{R \to \infty} \int_{\partial B'_R} \varphi_R^2 \partial_\nu \sum_{i=1}^n |\nabla_g u_i|^2 \, dA = \lim_{R \to \infty} \int_{\partial B'_R} \partial_\nu \sum_{i=1}^n |\nabla_g u_i|^2 \, dA.
\end{equation}
Next, we estimate the volume integral on the right-hand side of \eqref{ch15:equation:integration-by-parts-bochner-scalar}, denoted by $I_{\text{cross}}(R)$. The Cauchy--Schwarz inequality for Riemannian inner products yields
\begin{equation*}
\left| \varphi_R \left\langle \nabla_g \varphi_R, \nabla_g \sum_{i=1}^n |\nabla_g u_i|^2 \right\rangle \right| \leq \varphi_R |\nabla_g \varphi_R| \cdot \left| \nabla_g \sum_{i=1}^n |\nabla_g u_i|^2 \right|.
\end{equation*}
From Lemma \ref{ch15:lemma:truncation-gradient-integral}, the gradient of the cutoff function satisfies the pointwise bound
\begin{equation}\label{ch15:equation:truncation-gradient-bound-scalar}
|\nabla_g \varphi_R| \leq C R^{-3/2}
\end{equation}
for some constant $C > 0$ independent of $R$. From Lemma \ref{ch15:lemma:bochner-harmonic-simplified}, the gradient of the squared norm satisfies the decay estimate
\begin{equation}\label{ch15:equation:gradient-squared-norm-decay-2}
\left| \nabla_g \sum_{i=1}^n |\nabla_g u_i|^2 \right| = \mathcal{O}(r^{-\min(\tau,n-1)-1+\epsilon})
\end{equation}
as $r \to \infty$. Moreover, the far-region gradient is $2d_g e^{-R^3d_g^2}\nabla_gd_g$, with $d_g=r-2R_0$, while the remaining cutoff term is supported in a fixed compact annulus and is $O(R^{-3})$.
Combining \eqref{ch15:equation:truncation-gradient-bound-scalar} and \eqref{ch15:equation:gradient-squared-norm-decay-2} with the volume element estimate $dV_g = \mathcal{O}(r^{n-1}) dr$, we integrate over $B'_R$ and obtain
\begin{equation}\label{ch15:equation:cross-term-integral-estimate}
\begin{aligned}
\left| \int_{B'_R} \varphi_R \left\langle \nabla_g \varphi_R, \nabla_g \sum_{i=1}^n |\nabla_g u_i|^2 \right\rangle dV_g \right|
&\leq C R^{-3/2} \\
&\quad + C \int_{R_0}^{\infty} r^{\,n-\min(\tau,n-1)-1+\epsilon} e^{-c R^3 r^2} dr,
\end{aligned}
\end{equation}
where the first term also absorbs the fixed-annulus contribution, and the second term uses the far-region bound $|\nabla_g\varphi_R|\le 2d_g e^{-R^3d_g^2}$ with $d_g=r-2R_0$. The estimates $d_g\le r$ and $d_g\geq c r$ control the polynomial and Gaussian factors, respectively.
We set $a=n-\min(\tau,n-1)+\epsilon>0$. With this notation, the integrand is $r^{a-1}e^{-cR^3r^2}$. The change of variable $t=\sqrt{c}\,R^{3/2}r$ transforms the integral into
\begin{equation*}
c^{-a/2}R^{-3a/2}
\int_{\sqrt{c}\,R^{3/2}R_0}^{\infty}t^{a-1}e^{-t^2}\,dt .
\end{equation*}
Since $s\le n-1$, we have $a\ge\epsilon>0$. Consequently, the function $t^{a-1}e^{-t^2}$ has a finite integral on the positive half-line, independently of $R$, and the prefactor is $\mathcal O(R^{-3a/2})$.

Consequently, the right-hand side of \eqref{ch15:equation:cross-term-integral-estimate} tends to zero as $R \to \infty$ for every dimension $n \geq 3$. Therefore, we obtain
\begin{equation}\label{ch15:equation:cross-term-limit-zero-scalar}
\lim_{R \to \infty} \int_{B'_R} \varphi_R \left\langle \nabla_g \varphi_R, \nabla_g \sum_{i=1}^n |\nabla_g u_i|^2 \right\rangle dV_g = 0,
\end{equation}
which is the summed analogue of \eqref{ch15:equation:integral-decay-estimate}.
Substituting \eqref{ch15:equation:boundary-integral-limit-scalar} and \eqref{ch15:equation:cross-term-limit-zero-scalar} into \eqref{ch15:equation:integration-by-parts-bochner-scalar}, and combining with \eqref{ch15:equation:truncated-bochner-integral-scalar}, we arrive at the identity
\begin{equation}\label{ch15:equation:boundary-volume-limit-equality}
\begin{aligned}
\frac{1}{2} \lim_{R \to \infty} \int_{\partial B'_R} \partial_\nu \sum_{i=1}^n |\nabla_g u_i|^2 \, dA
= \lim_{R \to \infty} \int_{B'_R} \varphi_R^2 \Bigl( &\sum_{i=1}^n |\nabla_g^2 u_i|^2 \\
&+ \sum_{i=1}^n \operatorname{Ric}_g(\nabla_g u_i, \nabla_g u_i) \Bigr) dV_g.
\end{aligned}
\end{equation}
The volume integral on the right-hand side of \eqref{ch15:equation:boundary-volume-limit-equality} separates as
\begin{equation}\label{ch15:equation:full-integrand-separation}
\begin{aligned}
\int_{B'_R} \varphi_R^2 \left( \sum_{i=1}^n |\nabla_g^2 u_i|^2 + \sum_{i=1}^n \operatorname{Ric}_g(\nabla_g u_i, \nabla_g u_i) \right) dV_g
&= \int_{B'_R} \varphi_R^2 \sum_{i=1}^n |\nabla_g^2 u_i|^2 \, dV_g \\
&\quad + \int_{B'_R} \varphi_R^2 R_g \, dV_g\\
&\quad + \int_{B'_R} \varphi_R^2 \Theta \, dV_g.
\end{aligned}
\end{equation}
The decomposition \eqref{ch15:equation:full-integrand-separation} is precisely $a_R+b_R+c_R$. By \eqref{ch15:equation:boundary-integral-limit-scalar}, \eqref{ch15:equation:cross-term-limit-zero-scalar}, and Proposition \ref{ch15:proposition:adm-mass-harmonic-equivalence}(i), the weighted boundary flux converges to $2\,\admfactor\,m_{\mathrm{ADM}}$, while the truncation cross term converges to zero. Substitution into \eqref{ch15:equation:integration-by-parts-bochner-scalar} therefore proves \eqref{ch15:equation:truncated-flux-volume-limit}, including existence and finiteness of the limit.
\end{proof}

\begin{proposition}\label{ch15:proposition:master-mass-identity}
Let $(M^n, g)$ be an $n\geq3$-dimensional asymptotically flat manifold with decay exponent $\tau > \frac{n-2}{2}$. Let $\{u_i\}_{i=1}^n$ be the global harmonic functions of Lemma \ref{ch15:lemma:harmonic-asymptotic-expansion}, and let $\Theta$ be the remainder of \eqref{ch15:equation:ric-trace-scalar-final}. Then
\begin{equation}\label{ch15:equation:master-mass-identity}
\admfactor\,m_{\mathrm{ADM}} = \int_{M^n}\Big(\sum_{i=1}^n |\nabla_g^2 u_i|^2 + R_g\Big)\,dV_g + \int_{M^n} \Theta\,dV_g.
\end{equation}
In particular $\sum_{i=1}^n |\nabla_g^2 u_i|^2 \in L^1(M^n)$, and $\Theta \in L^1(M^n)$ by \eqref{ch15:equation:theta-integrability-check}.
\end{proposition}
\begin{proof}
Proposition \ref{ch15:proposition:truncated-flux-volume-limit} yields a finite limit of $a_R+b_R+c_R$. Dominated convergence yields
\begin{equation*}
b_R\longrightarrow\int_{M^n}R_g\,dV_g,
\qquad
c_R\longrightarrow\int_{M^n}\Theta\,dV_g,
\end{equation*}
because $R_g\in L^1(M^n)$ by Definition \ref{ch15:defn:asymptotically-flat-manifold} and $\Theta\in L^1(M^n)$ by \eqref{ch15:equation:theta-integrability-check}. Consequently, the term $a_R$ has a finite limit as well. Put
\begin{equation*}
f=\sum_{i=1}^n|\nabla_g^2u_i|^2,\qquad F_R=\mathbf 1_{B'_R}\varphi_R^2f.
\end{equation*}
Since $B'_R$ exhausts $M^n$ and $\varphi_R\to1$ pointwise, Fatou's lemma yields
\begin{equation*}
\int_{M^n}f\,dV_g\le\liminf_{R\to\infty}a_R<\infty.
\end{equation*}
Thus $f$ is integrable. Because $0\le F_R\le f$ and $F_R\to f$ pointwise, dominated convergence now yields
\begin{equation*}
\lim_{R\to\infty}a_R=\int_{M^n}\sum_{i=1}^n|\nabla_g^2u_i|^2\,dV_g<\infty.
\end{equation*}
Substituting the three limits into \eqref{ch15:equation:truncated-flux-volume-limit} proves \eqref{ch15:equation:master-mass-identity}.
\end{proof}

\begin{corollary}\label{ch15:corollary:ricci-mass-bochner-identity}
Let $M^n$ be an $n$-dimensional asymptotically flat manifold in the sense of Definition \ref{ch15:defn:asymptotically-flat-manifold} with decay exponent $\tau>\frac{n-2}{2}$ and $\operatorname{Ric}_g\geq0$. Let $u_i$ be the global harmonic functions of Lemma \ref{ch15:lemma:harmonic-asymptotic-expansion}. Then the summed Bochner integrand is globally integrable and
\begin{equation}\label{ch15:equation:mass-bochner-identity}
\admfactor\,m_{\mathrm{ADM}}=\int_{M^n}\Bigl(\sum_{i=1}^n|\nabla_g^2 u_i|^2+\sum_{i=1}^n\operatorname{Ric}_g(\nabla_g u_i,\nabla_g u_i)\Bigr)dV_g.
\end{equation}
In particular, both sides are finite and nonnegative.
\end{corollary}
\begin{proof}
Since $R_g+\Theta=\sum_i\operatorname{Ric}_g(\nabla_gu_i,\nabla_gu_i)$ by \eqref{ch15:equation:ric-trace-scalar-final}, Proposition \ref{ch15:proposition:master-mass-identity} yields
\begin{equation*}
\begin{aligned}
\admfactor\,m_{\mathrm{ADM}}
={}&\int_{M^n}\Bigl(\sum_i|\nabla_g^2u_i|^2+R_g\Bigr)dV_g+\int_{M^n}\Theta\,dV_g\\
={}&\int_{M^n}\Bigl(\sum_i|\nabla_g^2u_i|^2+\sum_i\operatorname{Ric}_g(\nabla_gu_i,\nabla_gu_i)\Bigr)dV_g.
\end{aligned}
\end{equation*}
The master identity also supplies finiteness. Nonnegativity follows from $\operatorname{Ric}_g\geq0$.
\end{proof}

\noindent The following result restates Theorem \ref{ch15:theorem:adm-mass-nonnegativity}.
\begin{theorem}
Let $M^n$ be an $n$-dimensional asymptotically flat manifold in the sense of Definition \ref{ch15:defn:asymptotically-flat-manifold} with decay exponent $\tau>\frac{n-2}{2}$ (the definition includes $R_g\in L^1(M^n)$), satisfying the curvature condition $\operatorname{Ric}_g \geq 0$. Then its ADM mass satisfies
\begin{equation*}
m_{\text{ADM}} = \admnormalization \lim_{R \to \infty} \int_{\partial B_R} \sum_{i,j=1}^n (\partial_j g_{ij} - \partial_i g_{jj}) \nu^i dA \geq 0,
\end{equation*}
where $\nu^i = \frac{x^i}{R}$ denotes the outward unit normal vector and obeys $\nu^i g_{ij}\nu^j = 1 + \mathcal{O}(R^{-\tau})$.
\end{theorem}
\begin{proof}
Corollary \ref{ch15:corollary:ricci-mass-bochner-identity} yields $\admfactor\,m_{\mathrm{ADM}}\geq0$, which is the desired inequality.
\end{proof}

\section{Mass Rigidity Theorem}
\label{ch15:section:rigidity-proof}
With nonnegativity settled by Theorem \ref{ch15:theorem:adm-mass-nonnegativity}, we turn to the equality case and prove that vanishing ADM mass forces the manifold to be isometric to Euclidean space $\mathbb{R}^n$.
\subsection{Triviality of the Hessian}
\label{ch15:subsection:hessian-triviality}
The first step is to show that zero ADM mass forces both the Hessians of our global harmonic functions and the Ricci quadratic form to vanish identically.
\begin{proposition}\label{ch15:proposition:hessian-triviality-mass-zero}
Let $M^n$ be an $n$-dimensional asymptotically flat manifold in the sense of Definition \ref{ch15:defn:asymptotically-flat-manifold} with decay exponent $\tau>\frac{n-2}{2}$, and $\operatorname{Ric}_g\geq0$ and $m_{\text{ADM}}=0$. Let $u_i$ denote global modified harmonic functions of Lemma \ref{ch15:lemma:harmonic-asymptotic-expansion}. Then the pointwise identities
\begin{equation}\label{ch15:equation:hessian-trivial}
\nabla_g^2 u_i \equiv 0, \quad \operatorname{Ric}_g(\nabla_g u_i,\nabla_g u_i) \equiv 0
\end{equation}
hold globally on $M^n$.
\end{proposition}
\begin{proof}
Corollary \ref{ch15:corollary:ricci-mass-bochner-identity} yields global integrability and
\begin{equation}\label{ch15:equation:global-integral-zero}
\int_{M^n}\sum_{i=1}^n\Bigl(|\nabla_g^2 u_i|^2 + \operatorname{Ric}_g(\nabla_g u_i,\nabla_g u_i)\Bigr)dV_g = \admfactor\,m_{\mathrm{ADM}} = 0.
\end{equation}
Both summands are continuous and pointwise nonnegative. Since the total integral vanishes, we infer that each summand vanishes identically. This proves
\begin{equation*}
\nabla_g^2 u_i \equiv 0,
\qquad
\operatorname{Ric}_g(\nabla_g u_i,\nabla_g u_i) \equiv 0,
\end{equation*}
for every $i$, which is \eqref{ch15:equation:hessian-trivial}.
\end{proof}
\subsection{Proof of Theorem \ref{ch15:theorem:mass-rigidity}}
\label{ch15:subsection:proof-mass-rigidity}
The vanishing Hessians now become geometric information: their gradients form a parallel frame whose associated map is a global isometry.
\begin{lemma}\label{ch15:lemma:global-orthonormality-gradient-fields}
Let $(M^n, g)$ be an $n$-dimensional asymptotically flat manifold in the sense of Definition \ref{ch15:defn:asymptotically-flat-manifold} with decay exponent $\tau>\frac{n-2}{2}$. Let $\{u_i\}_{i=1}^n$ be the family of global harmonic functions of Lemma \ref{ch15:lemma:harmonic-asymptotic-expansion}, and assume that $\nabla_g^2u_i\equiv0$ for every $i$. Then the gradient vector fields $\{\nabla_g u_i\}_{i=1}^n$ are parallel and satisfy the pointwise orthonormality relation
\begin{equation*}
g(\nabla_g u_i, \nabla_g u_j) = \delta_{ij}, \quad \forall p \in M^n.
\end{equation*}
\end{lemma}
\begin{proof}
We divide our argument into four steps.

\medskip
We first show that vanishing Hessian implies parallel gradient fields.

\noindent By hypothesis, the Hessian of each harmonic function $u_i$ vanishes identically on $M^n$:
\begin{equation*}
\nabla_g^2 u_i \equiv 0, \quad i = 1, 2, \dots, n.
\end{equation*}
Recall the invariant definition of the Hessian tensor for a smooth function $f \in C^\infty(M)$. For any smooth vector fields $X, Y \in \mathfrak{X}(M)$, we have
\begin{equation*}
\nabla_g^2 f(X, Y) = g\big(\nabla_X (\nabla_g f), Y\big),
\end{equation*}
where $\nabla$ denotes the Levi-Civita connection of $(M^n, g)$. The metric $g$ is non-degenerate at every point $p \in M^n$, and therefore the musical isomorphism $\flat: T_pM \to T_p^*M$ defined by $v \mapsto g(v, \cdot)$ is a linear isomorphism. Consequently, the identity $g(v, w) = 0$ holds for every $w \in T_pM$ if and only if $v = 0$. Applying this equivalence to $v = \nabla_X (\nabla_g f)$ yields that $\nabla_g^2 f(X, Y) = 0$ for all $Y \in T_pM$ is equivalent to
\begin{equation*}
\nabla_X (\nabla_g f) = 0, \quad \forall X \in T_pM, \, \forall p \in M^n.
\end{equation*}
By definition, a vector field $V \in \mathfrak{X}(M)$ satisfying $\nabla_X V = 0$ for all $X \in \mathfrak{X}(M)$ is a \textbf{parallel vector field}. Applying this equivalence to each $u_i$, we conclude that every gradient field $\nabla_g u_i$ is a parallel vector field on $M^n$.

\medskip
Next, we prove that inner products of parallel vector fields are constant.

\noindent Let $V, W \in \mathfrak{X}(M)$ be arbitrary parallel vector fields. By compatibility of the Levi-Civita connection with the Riemannian metric, for any smooth vector field $Z \in \mathfrak{X}(M)$, the directional derivative of the inner product $g(V, W)$ satisfies
\begin{equation}
\label{ch15:equation:metric-compatibility-inner-product}
Z \cdot g(V, W) = g(\nabla_Z V, W) + g(V, \nabla_Z W).
\end{equation}
Since $V$ and $W$ are parallel, the identities $\nabla_Z V = 0$ and $\nabla_Z W = 0$ hold for every $Z$. Substituting into \eqref{ch15:equation:metric-compatibility-inner-product} yields
\begin{equation}
\label{ch15:equation:inner-product-derivative-zero}
Z \cdot g(V, W) = 0, \quad \forall Z \in \mathfrak{X}(M).
\end{equation}
The directional derivative $Z \cdot g(V,W)$ coincides with the action of the exterior derivative $d\left(g(V,W)\right)$ on $Z$, that is, we have $Z \cdot g(V,W) = d\left(g(V,W)\right)(Z)$. Equation \eqref{ch15:equation:inner-product-derivative-zero} thus implies $d\left(g(V,W)\right) \equiv 0$ on $M^n$. On any connected smooth manifold, a smooth function with identically zero exterior derivative is globally constant.
By definition, an asymptotically flat manifold is connected. Therefore, for each pair $(i, j)$, the inner product $g(\nabla_g u_i, \nabla_g u_j)$ is a global constant on $M^n$. We denote this constant by $C_{ij} \in \mathbb{R}$, and consequently
\begin{equation}
\label{ch15:equation:inner-product-constant}
g(\nabla_g u_i, \nabla_g u_j)(p) = C_{ij}, \quad \forall p \in M^n.
\end{equation}

\medskip
We then evaluate the constant $C_{ij}$ asymptotically.

To determine $C_{ij}$, we examine the asymptotic behavior of $g(\nabla_g u_i, \nabla_g u_j)$ as $r \to \infty$ using the expansion from Lemma \ref{ch15:lemma:harmonic-asymptotic-expansion}.
By construction, each harmonic function admits the decomposition
\begin{equation}
\label{ch15:equation:harmonic-decomposition-step3}
u_i = x_i + w_i,
\end{equation}
where $x_i$ are the Euclidean coordinate functions on the asymptotic chart, and the perturbation term satisfies the Bartnik-type decay estimate
\begin{equation}
\label{ch15:equation:perturbation-decay-step3}
w_i = \mathcal{O}\left(r^{1-\min(\tau,n-1)+\epsilon}\right), \quad \nabla_g w_i = \mathcal{O}\left(r^{-\min(\tau,n-1)+\epsilon}\right)
\end{equation}
as $r \to \infty$ for every $\epsilon>0$, by Lemma \ref{ch15:lemma:harmonic-asymptotic-expansion}.
Taking the Riemannian gradient of both sides of \eqref{ch15:equation:harmonic-decomposition-step3}, we obtain
\begin{equation*}
\nabla_g u_i = \nabla_g x_i + \nabla_g w_i.
\end{equation*}
We expand the inner product by bilinearity of $g$:
\begin{equation}
\label{ch15:equation:inner-product-expansion-step3}
\begin{aligned}
g(\nabla_g u_i, \nabla_g u_j)
&= g\big(\nabla_g x_i + \nabla_g w_i, \nabla_g x_j + \nabla_g w_j\big) \\
&= g(\nabla_g x_i, \nabla_g x_j) + g(\nabla_g x_i, \nabla_g w_j) + g(\nabla_g w_i, \nabla_g x_j) + g(\nabla_g w_i, \nabla_g w_j).
\end{aligned}
\end{equation}
We analyze the asymptotic order of each term on the right-hand side in turn.
First, recall the fundamental identity for gradients of functions. For any smooth functions $f, h$, we have
\begin{equation*}
g(\nabla_g f, \nabla_g h) = g^{kl} \partial_k f \, \partial_l h.
\end{equation*}
For $f = x_i$ and $h = x_j$, we have $\partial_k x_i = \delta_{ki}$ and $\partial_l x_j = \delta_{lj}$, and therefore
\begin{equation}
\label{ch15:equation:gradient-coordinate-inner-product}
g(\nabla_g x_i, \nabla_g x_j) = g^{kl} \delta_{ki} \delta_{lj} = g^{ij}.
\end{equation}
By Definition \ref{ch15:defn:asymptotically-flat-manifold}, the metric tensor satisfies $g_{ij} = \delta_{ij} + \mathcal{O}(r^{-\tau})$ with $\tau > \frac{n-2}{2}$. Write $g_{ij} = \delta_{ij} + h_{ij}$ where $h_{ij} = \mathcal{O}(r^{-\tau})$. The inverse metric satisfies the matrix identity $g^{ik}g_{kj} = \delta^i_j$. Substituting the expansion yields
\begin{equation*}
(\delta^{ik} + h^{ik})(\delta_{kj} + h_{kj}) = \delta^i{}_j + h^i{}_j + h_j{}^i + \mathcal{O}(r^{-2\tau}) = \delta^i{}_j,
\end{equation*}
where $h^{ij}$ denotes the perturbation of the inverse metric. Equating the sum of first-order terms to zero yields $h^i{}_j + h_j{}^i = 0$ at leading order, that is, the inverse perturbation satisfies $h^{ij} = -h_{ij} + \mathcal{O}(r^{-2\tau})$, and consequently the inverse metric inherits the same decay rate:
\begin{equation*}
g^{ij} = \delta^{ij} + \mathcal{O}(r^{-\tau}).
\end{equation*}
Combining with \eqref{ch15:equation:gradient-coordinate-inner-product}, we conclude
\begin{equation}
\label{ch15:equation:leading-term-asymptotic}
g(\nabla_g x_i, \nabla_g x_j) = \delta_{ij} + \mathcal{O}(r^{-\tau}), \quad r \to \infty.
\end{equation}
Next, we bound the cross terms $g(\nabla_g x_i, \nabla_g w_j)$ and $g(\nabla_g w_i, \nabla_g x_j)$. By the Cauchy-Schwarz inequality for the Riemannian inner product:
\begin{equation}
\label{ch15:equation:cauchy-schwarz-cross-term}
\big|g(\nabla_g x_i, \nabla_g w_j)\big| \leq |\nabla_g x_i|_g \cdot |\nabla_g w_j|_g.
\end{equation}
Equation \eqref{ch15:equation:leading-term-asymptotic} yields $|\nabla_g x_i|_g^2 = g^{ii} = 1 + \mathcal{O}(r^{-\tau})$; hence $|\nabla_g x_i|_g = \mathcal{O}(1)$ as $r \to \infty$. Equation \eqref{ch15:equation:perturbation-decay-step3} likewise yields $|\nabla_g w_j|_g = \mathcal{O}\left(r^{-\min(\tau,n-1)+\epsilon}\right)$. Substituting into \eqref{ch15:equation:cauchy-schwarz-cross-term} yields
\begin{equation}
\label{ch15:equation:cross-term-order-2}
g(\nabla_g x_i, \nabla_g w_j) = \mathcal{O}\left(r^{-\min(\tau,n-1)+\epsilon}\right), \quad r \to \infty.
\end{equation}
The same estimate holds for $g(\nabla_g w_i, \nabla_g x_j)$ by symmetry.
Finally, the quadratic perturbation term satisfies
\begin{equation}
\label{ch15:equation:quadratic-perturbation-order}
g(\nabla_g w_i, \nabla_g w_j) = \mathcal{O}\left(r^{-2\min(\tau,n-1)+2\epsilon}\right).
\end{equation}
For $0<\epsilon<\min(\tau,n-1)$, this term decays strictly faster than the cross terms in \eqref{ch15:equation:cross-term-order-2}; choosing such an $\epsilon$ proves the following limit.
Substituting \eqref{ch15:equation:leading-term-asymptotic}, \eqref{ch15:equation:cross-term-order-2}, and \eqref{ch15:equation:quadratic-perturbation-order} back into the expansion \eqref{ch15:equation:inner-product-expansion-step3}, we obtain the asymptotic limit
\begin{equation}
\label{ch15:equation:inner-product-limit-infinity}
\lim_{r \to \infty} g(\nabla_g u_i, \nabla_g u_j)(p) = \delta_{ij}.
\end{equation}

\medskip
Finally, we deduce global orthonormality.

\noindent From Step 2, the inner product $g(\nabla_g u_i, \nabla_g u_j)$ equals the constant $C_{ij}$ at every point $p \in M^n$. Therefore, its limit as $r \to \infty$ coincides with the constant itself:
\begin{equation*}
C_{ij} = \lim_{r \to \infty} g(\nabla_g u_i, \nabla_g u_j)(p).
\end{equation*}
Combining this with \eqref{ch15:equation:inner-product-limit-infinity} yields
\begin{equation*}
C_{ij} = \delta_{ij}.
\end{equation*}
Substitution into \eqref{ch15:equation:inner-product-constant} therefore yields
\begin{equation*}
g(\nabla_g u_i, \nabla_g u_j) = \delta_{ij}, \quad \forall p \in M^n.
\end{equation*}

\end{proof}
The common isometry argument is isolated in the following proposition.
\begin{proposition}\label{ch15:proposition:parallel-harmonic-isometry}
Let $(M^n,g)$ be asymptotically flat in the sense of Definition \ref{ch15:defn:asymptotically-flat-manifold}, and let $u_i$ be the global harmonic functions of Lemma \ref{ch15:lemma:harmonic-asymptotic-expansion}. If $\nabla_g^2u_i\equiv0$ for every $i$, then
\begin{equation*}
\Phi(p)=\bigl(u_1(p)-u_1(p_0),\dots,u_n(p)-u_n(p_0)\bigr),
\end{equation*}
with any fixed base point $p_0\in M^n$, is a global isometry from $(M^n,g)$ to $(\mathbb R^n,\delta)$.
\end{proposition}
\begin{proof}
Lemma \ref{ch15:lemma:global-orthonormality-gradient-fields} shows that the fields $\nabla_gu_i$ are parallel and satisfy
\begin{equation}\label{ch15:equation:common-orthonormal-frame}
g(\nabla_gu_i,\nabla_gu_j)=\delta_{ij}.
\end{equation}
Consequently, they form a global parallel orthonormal frame. For all vector fields $X,Y$, parallelism yields $R(X,Y)\nabla_gu_k=0$ for each $k$, and hence the curvature tensor vanishes identically.
The pointwise linear independence of the gradients implies that $D\Phi$ has full rank. Moreover, for all tangent vectors $X,Y$:
\begin{equation*}
(\Phi^*\delta)(X,Y)=\sum_{i=1}^nX(u_i)Y(u_i)
=\sum_{i=1}^ng(\nabla_gu_i,X)g(\nabla_gu_i,Y)=g(X,Y),
\end{equation*}
where the last equality uses \eqref{ch15:equation:common-orthonormal-frame}. Thus $\Phi$ is a local isometry and $|\det D\Phi|=1$ in local orthonormal frames. Since $(M^n,g)$ is connected and complete, Theorem \ref{ch15:theorem:covering-map-criterion} shows that $\Phi$ is a covering map. Simple connectivity of $\mathbb R^n$ then makes it a global diffeomorphism \cite{ch15:Hatcher2002}. The identity $\Phi^*\delta=g$ therefore proves that $\Phi$ is a global isometry.
\end{proof}

\noindent The following result restates Theorem \ref{ch15:theorem:mass-rigidity}.
\begin{theorem}
Let $M^n$ be an $n$-dimensional asymptotically flat manifold in the sense of Definition \ref{ch15:defn:asymptotically-flat-manifold} with decay exponent $\tau>\frac{n-2}{2}$, satisfying $\operatorname{Ric}_g\geq 0$ and $m_{\text{ADM}}=0$. Then $M^n$ is isometric to Euclidean space $\mathbb{R}^n$.
\end{theorem}
\begin{proof}
Proposition \ref{ch15:proposition:hessian-triviality-mass-zero} yields $\nabla_g^2u_i\equiv0$ for every $i$. Proposition \ref{ch15:proposition:parallel-harmonic-isometry} therefore yields a global isometry from $(M^n,g)$ to $(\mathbb R^n,\delta)$.
\end{proof}
\begin{remark}\label{ch15:remark:mass-rigidity-physical}
Under the hypotheses of Theorem \ref{ch15:theorem:mass-rigidity}, the zero-mass asymptotically flat time slice is isometric to Euclidean space.
\end{remark}
\section{A Conditional Scalar-Curvature Criterion and a Perturbative Theorem}\label{ch15:section:scalar-curvature-pmt}
\subsection{Nonnegative Scalar Curvature and Rigidity}
\label{ch15:subsection:scalar-mass-nonnegativity}
Proposition \ref{ch15:proposition:master-mass-identity} now specializes to nonnegative scalar curvature and the integral remainder condition. Both nonnegativity and rigidity follow from the same identity used in the Ricci case.

\noindent The following result restates Theorem \ref{ch15:theorem:pmt-nonnegative-scalar}.
\begin{theorem}
Let $(M^n, g)$ be an $n\geq3$-dimensional asymptotically flat manifold, with decay exponent $\tau > \frac{n-2}{2}$. Assume the scalar curvature satisfies
\begin{equation}\label{ch15:equation:scalar-curvature-condition-non}
R_g \geq 0,
\end{equation}
and assume that the remainder $\Theta$ in \eqref{ch15:equation:ric-trace-scalar-final} satisfies \eqref{ch15:equation:theta-integral-nonnegative}. Then the ADM mass satisfies $m_{\text{ADM}} \geq 0$. Furthermore, if $m_{\text{ADM}} = 0$, then $M^n$ is isometric to the Euclidean space $\mathbb{R}^n$.
\end{theorem}
\begin{proof}
Write
\begin{equation*}
A:=\int_{M^n}\sum_{i=1}^n|\nabla_g^2u_i|^2\,dV_g,
\qquad
B:=\int_{M^n}R_g\,dV_g,
\qquad
C:=\int_{M^n}\Theta\,dV_g .
\end{equation*}
Proposition \ref{ch15:proposition:master-mass-identity} yields $\admfactor\,m_{\mathrm{ADM}}=A+B+C$. The hypotheses $R_g\geq0$ and \eqref{ch15:equation:theta-integral-nonnegative} imply $A,B,C\geq0$, hence $m_{\mathrm{ADM}}\geq0$. If $m_{\mathrm{ADM}}=0$, then $A=B=C=0$. Continuity and nonnegativity of the Hessian integrand therefore give $\nabla_g^2u_i\equiv0$ for every $i$. Proposition \ref{ch15:proposition:parallel-harmonic-isometry} now yields a global isometry from $(M^n,g)$ to $(\mathbb R^n,\delta)$.
\end{proof}

\begin{remark}\label{ch15:remark:theta-hypothesis-scalar}
The scalar-curvature branch has three mutually reinforcing technical facets: an explicit integral defect term, a Gram-normalized Bochner identity, and a vanishing-flux criterion. Together they show how the harmonic coordinate frame mediates between scalar curvature and the ADM mass, and they provide concrete analytic routes for controlling the remainder.
\begin{itemize}
\item[(i)] \emph{The integral defect term.} Proposition \ref{ch15:proposition:master-mass-identity} yields
\begin{equation*}
\admfactor\,m_{\mathrm{ADM}} = \int_{M^n}\Big(\sum_i|\nabla_g^2u_i|^2 + R_g\Big)\,dV_g + \int_{M^n}\Theta\,dV_g,
\end{equation*}
with the first integrand pointwise nonnegative and hypothesis \eqref{ch15:equation:theta-integral-nonnegative} prescribing the sign of the second integral. Write $G_{ij}=g(\nabla_g u_i,\nabla_g u_j)$ for the Gram matrix of the gradient frame. In any $g$-orthonormal frame one has
\begin{equation*}
\Theta=\operatorname{tr}\bigl(\mathcal{R}(C^TC-I)\bigr),
\end{equation*}
where $\mathcal{R}$ is the matrix of the Ricci tensor and $C$ is defined by $\nabla_gu_i=\sum_ac_{ia}E_a$ below. In this row convention $G=CC^T$, whereas the unweighted Ricci sum is $\operatorname{tr}(\mathcal R C^TC)$.
\item[(ii)] \emph{The Gram-normalized Bochner identity.} Contracting the polarized Bochner identity with the inverse Gram matrix $(G^{-1})^{ij}$ in place of the Euclidean frame eliminates the remainder algebraically: since $\nabla_g u_i=\sum_a c_{ia}E_a$ in a $g$-orthonormal frame $\{E_a\}$ implies $G=CC^T$ and hence $C^TG^{-1}C=I$, one obtains
\begin{equation*}
\sum_{i,j}(G^{-1})^{ij}\operatorname{Ric}_g(\nabla_g u_i,\nabla_g u_j)=\operatorname{tr}\mathcal{R}=R_g
\end{equation*}
exactly. Differentiating the Gram determinant therefore yields, on the exterior region where $\{\nabla_g u_i\}$ is a frame (Lemma \ref{ch15:lemma:harmonic-coordinate-chart}):
\begin{equation*}
\tfrac12\Delta_g\log\det G + \tfrac12\big|G^{-1/2}\nabla_g G\,G^{-1/2}\big|^2 = Q + R_g,
\end{equation*}
where $Q=\sum_{i,j}(G^{-1})^{ij}\langle\nabla_g^2u_i,\nabla_g^2u_j\rangle_g\geq0$ as the trace of the product of the two positive semi-definite matrices $(G^{-1})^{ij}$ and $\langle\nabla_g^2u_i,\nabla_g^2u_j\rangle_g$. The gradient term on the left-hand side is of order $\mathcal{O}(r^{-2\tau'-2})$. At infinity, the Gram matrix and its determinant satisfy
\begin{equation*}
G-I=\mathcal O(r^{-\tau'}),\qquad
\log\det G-\operatorname{tr}(G-I)=\mathcal O(r^{-2\tau'}),
\end{equation*}
and the derivative of the second-order remainder is $\mathcal O(r^{-2\tau'-1})$. Its sphere flux is therefore $\mathcal O(R^{n-2\tau'-2})=o(1)$. Since the flux of $\frac12\partial_\nu\operatorname{tr}G$ is $\admfactor\,m_{\mathrm{ADM}}$, the flux of $\frac12\partial_\nu\log\det G$ has the same limit, with the gradient term retained explicitly in the integrated identity.
\item[(iii)] \emph{A vanishing-flux criterion.} Inverse-Gram contraction yields scalar curvature as an exact trace, while the unnormalized frame produces the explicit remainder $\Theta$. In particular, the remainder integral vanishes whenever $\Theta$ is the divergence of a vector field whose flux vanishes at infinity. Interior curvature information can therefore be tested through a boundary flux within the same coordinate--Bochner framework.
\end{itemize}
\end{remark}
\subsection{Perturbative Positive Mass Theorem in a Euclidean Neighborhood}
\label{ch15:subsection:perturbative-pmt}
Near the Euclidean metric, the quadratic structure of scalar curvature in harmonic coordinates supplies positivity without the integral sign hypothesis. We use this structure to prove our perturbative statement.
\begin{definition}\label{ch15:defn:weighted-sup-norm}
For $h\in C^{2,\alpha}(\mathbb{R}^n)$ with $\alpha\in(0,1)$ and $\tau>0$, define
\begin{equation*}
\begin{aligned}
\|h\|_{C^{2,\alpha}_\tau}:=&\sup_{x\in\mathbb{R}^n}\langle x\rangle^{\tau}\Bigl(|h(x)|+\langle x\rangle|\partial h(x)|+\langle x\rangle^{2}|\partial^{2}h(x)|\Bigr)\\
&+\sup_{x\neq y}\bigl(\langle x\rangle^{\tau+2+\alpha}+\langle y\rangle^{\tau+2+\alpha}\bigr)\frac{|\partial^{2}h(x)-\partial^{2}h(y)|}{|x-y|^{\alpha}},
\end{aligned}
\end{equation*}
where $\langle x\rangle=(1+|x|^{2})^{1/2}$ and the second supremum is taken over $|x-y|\leq 1$.
\end{definition}
\begin{lemma}\label{ch15:lemma:global-harmonic-gauge}
Let $g=\delta+h$ be a Riemannian metric on $\mathbb{R}^n$ with $n\geq3$. Assume the decay in Definition \ref{ch15:defn:asymptotically-flat-manifold} with exponent $\tau>(n-2)/2$, and suppose that $\|h\|_{C^{2,\alpha}_\tau}\leq\varepsilon$ for a sufficiently small $\varepsilon=\varepsilon(n,\tau,\alpha)$. Then there exists a diffeomorphism $\Psi=(u_1,\dots,u_n)\colon\mathbb{R}^n\to\mathbb{R}^n$ with each $u_i$ globally $g$-harmonic, and $\Psi-\mathrm{id}\in C^{2,\alpha}_{\mathrm{loc}}(\mathbb{R}^n)$, and weighted $C^{2,\alpha}$ bounds proportional to $\|h\|_{C^{2,\alpha}_\tau}$, and $g':=(\Psi^{-1})^{*}g=\delta+h'$ satisfying the exact harmonic coordinate condition
\begin{equation}\label{ch15:equation:global-harmonic-condition}
\partial_j\bigl(\sqrt{g'}\,g'^{\,jl}\bigr)=0\quad\text{on }\mathbb{R}^n,\qquad l=1,\dots,n,
\end{equation}
and $\|h'\|_{C^{2,\alpha}_{\tau'}}\leq C\|h\|_{C^{2,\alpha}_\tau}$ for every $\tau'\in\bigl(\frac{n-2}{2},\min(\tau,n-1)\bigr)$. Moreover $m_{\mathrm{ADM}}(g')=m_{\mathrm{ADM}}(g)$.
\end{lemma}
\begin{proof}
We fix an exponent $\tau'$ in the stated interval and choose $s\in(\tau',\min(\tau,n-1))$ such that $\kappa=1-s$ is nonexceptional for the Laplacian. Choose $q>n$ and use Bartnik's weighted Sobolev spaces with growth-weight convention. Since $\|h\|_{C^{2,\alpha}_\tau}\le\varepsilon$, the source satisfies
\begin{equation*}
\|-\Delta_gx_i\|_{L^q_{\kappa-2}}
\le C\|h\|_{C^{2,\alpha}_\tau}.
\end{equation*}
For sufficiently small $\varepsilon$, the operator $\Delta_g$ is uniformly close to $\Delta_\delta$ in the weighted operator norm. If $\kappa<0$, Bartnik's Proposition 2.2 yields an isomorphism. If $\kappa>0$, which can occur only when $n=3$, then $\kappa<1/2$; the constant-kernel and index argument in Case 2 of Proposition \ref{ch15:proposition:modified-harmonic-existence}, based on Bartnik's Proposition 2.2 and Corollary 2.3, yields a trivial cokernel. In either case, a bounded right inverse on a complement of the finite-dimensional kernel yields a solution $w_i\in W^{2,q}_{\kappa}$ of $\Delta_gw_i=-\Delta_gx_i$ satisfying
\begin{equation*}
\|w_i\|_{W^{2,q}_{\kappa}}\le C\|h\|_{C^{2,\alpha}_\tau}.
\end{equation*}
Weighted Morrey estimates and rescaled Schauder estimates on dyadic annuli consequently give
\begin{equation}\label{ch15:equation:global-gauge-pointwise}
|w_i|\le C\varepsilon\langle x\rangle^{1-s},\qquad
|\nabla w_i|\le C\varepsilon\langle x\rangle^{-s},\qquad
|\nabla^2w_i|\le C\varepsilon\langle x\rangle^{-s-1}.
\end{equation}
The same bounds hold at the lower exponent $\tau'$. Choosing $\varepsilon$ small makes $\|\nabla w_i\|_{C^0}<1/2$, hence $D\Psi=I+\nabla w$ is everywhere invertible. Since $w=o(r)$, the map $\Psi$ is proper. Thus $\Psi:\mathbb R^n\to\mathbb R^n$ is a proper local diffeomorphism, hence a covering map, and simple connectivity of $\mathbb R^n$ makes it a diffeomorphism. Interior Schauder estimates on compact sets and \eqref{ch15:equation:global-gauge-pointwise} give the stated local and weighted regularity.

Writing $y=\Psi(x)$, one has $\partial_{y_j}=(I+\nabla w)^{-1}\partial_{x_j}$ and
\begin{equation*}
h'_{jl}=h_{jl}-\partial_jw_l-\partial_lw_j+\mathcal O(|\partial w|^2+|h||\partial w|).
\end{equation*}
Thus $\|h'\|_{C^{2,\alpha}_{\tau'}}\le C\|h\|_{C^{2,\alpha}_\tau}$. The exact condition \eqref{ch15:equation:global-harmonic-condition} restates $\Delta_gu_l=0$ in $u$-coordinates. Finally, the mass equality follows from Lemma \ref{ch15:lemma:adm-chart-invariance}.
\end{proof}
\begin{lemma}\label{ch15:lemma:scalar-curvature-quadratic-expansion}
Let $g=\delta+h$ be a Riemannian metric on $\mathbb{R}^n$ with $\|h\|_{C^2}\leq \frac12$. Then
\begin{equation}\label{ch15:equation:scalar-expansion}
R_g=\partial_i V^i+Q_2(h,\partial h)+Q_{\geq3}(h,\partial h),\qquad
V^i=\partial_jh_{ij}-\partial_ih_{jj}+V_2^i,
\end{equation}
where $V_2^i$ is an explicit nonlinear expression of at least quadratic order and satisfies $V_2^i=\mathcal{O}(|h||\partial h|)$:
\begin{equation}\label{ch15:equation:q-two}
Q_2=\tfrac12\,\partial_ih_{jk}\,\partial_jh_{ik}-\tfrac14\,\partial_ih_{jk}\,\partial_ih_{jk}-\tfrac14\,(\partial_ih_{kk})(\partial_ih_{jj}),
\end{equation}
and $|Q_{\geq3}|\leq C_n|h||\partial h|^{2}$. Moreover, if $h=\mathcal{O}(r^{-\tau})$ and $\partial h=\mathcal{O}(r^{-\tau-1})$ with $2\tau>n-2$, then integration by parts yields
\begin{equation}\label{ch15:equation:q-two-integrated}
\int_{\mathbb{R}^n}Q_2\,dx=\tfrac12\|\partial_jh_{ij}\|_{L^2}^{2}-\tfrac14\|\partial h\|_{L^2}^{2}-\tfrac14\|\nabla\operatorname{tr}h\|_{L^2}^{2}.
\end{equation}
\end{lemma}
\begin{proof}
The Ricci tensor is $R_{jl}=\partial_i\Gamma^i_{jl}-\partial_l\Gamma^i_{ji}+\Gamma^i_{jl}\Gamma^m_{im}-\Gamma^m_{ji}\Gamma^i_{ml}$, and contracting with $g^{jl}$ and rearranging yields the exact identity
\begin{equation}\label{ch15:equation:ricci-divergence-exact}
R_g=\partial_i\bigl(g^{jk}\Gamma^i_{jk}-g^{ij}\Gamma^k_{jk}\bigr)+Q,\qquad
\begin{aligned}
Q={}&g^{ja}g^{lb}\partial_ig_{ab}\Gamma^i_{jl}
-g^{ia}g^{jb}\partial_ig_{ab}\Gamma^l_{jl}\\
&+g^{jl}\bigl(\Gamma^i_{jl}\Gamma^m_{im}-\Gamma^m_{ji}\Gamma^i_{ml}\bigr),
\end{aligned}
\end{equation}
where $\partial_ig_{ab}=g_{ac}\Gamma^c_{ib}+g_{bc}\Gamma^c_{ia}$ and $\partial_ig^{jk}=-g^{jc}\Gamma^k_{ic}-g^{kc}\Gamma^j_{ic}$ are used. To linear order in $h$, we have $g^{jk}\Gamma^i_{jk}-g^{ij}\Gamma^k_{jk}=\partial_jh_{ij}-\partial_ih_{jj}$, which is the linear part $V_1$ of $V$. The quadratic part of $Q$ is the sum of three contributions.

\medskip
We estimate the first contribution.

\noindent The inverse-metric variation in the first term of \eqref{ch15:equation:ricci-divergence-exact} yields
\begin{equation}\label{ch15:equation:a-two}
\begin{aligned}
A_2=\partial_ih^{jl}\,\Gamma^i_{jl}[1]&=\tfrac12\sum_{i,j,l}\partial_ih_{jl}\bigl(\partial_jh_{li}+\partial_lh_{ji}-\partial_ih_{jl}\bigr)\\
&=\partial_ih_{jk}\,\partial_jh_{ik}-\tfrac12\,\partial_ih_{jk}\,\partial_ih_{jk},
\end{aligned}
\end{equation}
where $\Gamma^i_{jl}[1]=\frac12\delta^{ik}(\partial_jh_{lk}+\partial_lh_{jk}-\partial_kh_{jl})$. The two cross terms both equal $\partial_ih_{jk}\partial_jh_{ik}$ after relabeling indices, hence \eqref{ch15:equation:a-two} follows.

\medskip
Next, we estimate the second contribution.

\noindent The inverse-metric variation in the second term of \eqref{ch15:equation:ricci-divergence-exact} yields
\begin{equation}\label{ch15:equation:b-two}
B_2=(\partial_lg^{jl})[1]\,\Gamma^i_{ji}[1]=-\tfrac12\,(\partial_jh_{ij})(\partial_ih_{kk}),
\end{equation}
since $\Gamma^i_{ji}[1]=\frac12\partial_jh_{ii}$; the remaining inverse-metric terms are of total degree $\geq3$.

\medskip
Finally, we estimate the third contribution.

\noindent The Christoffel products in \eqref{ch15:equation:ricci-divergence-exact} contribute
\begin{equation}\label{ch15:equation:c-two-products}
\delta^{jl}\bigl(\Gamma^i_{im}[1]\Gamma^m_{jl}[1]-\Gamma^i_{ml}[1]\Gamma^m_{ji}[1]\bigr).
\end{equation}
The first product in \eqref{ch15:equation:c-two-products} equals $(\frac12\partial_jh_{kk})(\partial_ih_{ij}-\frac12\partial_jh_{ll})$, since $\delta^{jl}\Gamma^m_{jl}[1]=\partial_jh_{mj}-\frac12\partial_mh_{jj}$. A direct nine-term contraction yields
\begin{equation*}
\delta^{jl}\Gamma^i_{ml}[1]\Gamma^m_{ji}[1]=\tfrac14\bigl(-\partial_ih_{jk}\partial_ih_{jk}+2\partial_ih_{jk}\partial_jh_{ik}\bigr),
\end{equation*}
hence
\begin{equation}\label{ch15:equation:c-two}
\begin{aligned}
C_2={}&\tfrac12(\partial_jh_{kk})(\partial_ih_{ij})-\tfrac14(\partial_ih_{kk})(\partial_ih_{jj})\\
&+\tfrac14\,\partial_ih_{jk}\partial_ih_{jk}-\tfrac12\,\partial_ih_{jk}\partial_jh_{ik}.
\end{aligned}
\end{equation}
Collecting \eqref{ch15:equation:a-two}, \eqref{ch15:equation:b-two}, and \eqref{ch15:equation:c-two} yields \eqref{ch15:equation:q-two}. The trace contribution equals $|\nabla\operatorname{tr}h|^2$. Terms of total degree at least three in $(h,\partial h)$, with at least two factors of $\partial h$, remain in $Q_{\geq3}$ and satisfy $|Q_{\geq3}|\leq C_n|h||\partial h|^{2}$. Terms containing $h\,\partial^2h$ have been moved into $\partial_iV_2^i$.

To obtain \eqref{ch15:equation:q-two-integrated}, we integrate \eqref{ch15:equation:q-two} over $\mathbb{R}^n$. The boundary terms at infinity vanish because $h=\mathcal O(r^{-\tau})$ and $\partial h=\mathcal{O}(r^{-\tau-1})$ with $2\tau>n-2$, and
\begin{equation}\label{ch15:equation:t-ibp}
\int_{\mathbb{R}^n}\partial_ih_{jk}\,\partial_jh_{ik}\,dx=\int_{\mathbb{R}^n}(\partial_jh_{jk})(\partial_ih_{ik})\,dx=\|\partial_jh_{ij}\|_{L^2}^{2},
\end{equation}
by two integrations by parts. Substituting \eqref{ch15:equation:t-ibp} into the integral of \eqref{ch15:equation:q-two} yields \eqref{ch15:equation:q-two-integrated}.
\end{proof}
\begin{lemma}\label{ch15:lemma:conformal-reduction-scalar-flat}
Let $g=\delta+h$ on $\mathbb{R}^n$ with $n\geq3$. Suppose that $\tau>n-2$, that $R_g$ is integrable and nonnegative, and that $\|h\|_{C^{2,\alpha}_\tau}\leq\varepsilon$ for sufficiently small $\varepsilon$. Then there is a function $\varphi=1+v$ with $v\in C^{2,\alpha}(\mathbb{R}^n)$ and $\frac12\leq\varphi\leq\frac32$, satisfying
\begin{equation}\label{ch15:equation:conformal-factor-equation}
-c_n\Delta_g\varphi+R_g\varphi=0\quad\text{on }\mathbb{R}^n,\qquad c_n=\frac{4(n-1)}{n-2},
\end{equation}
and $\varphi=1+A\,r^{2-n}+o(r^{2-n})$ as $r\to\infty$ with
\begin{equation*}
A=-\frac{1}{4(n-1)\omega_{n-1}}\int_{\mathbb{R}^n}R_g\varphi\,dV_g\leq0.
\end{equation*}
The conformal metric $\tilde g=\varphi^{\frac{4}{n-2}}g$ is scalar-flat, satisfies $\|\tilde g-\delta\|_{C^{2,\alpha}_{\tau'}}\leq C\|h\|_{C^{2,\alpha}_\tau}$ for every $\tau'\in\bigl(\frac{n-2}{2},\min(\tau,n-2)\bigr)$, and
\begin{equation}\label{ch15:equation:conformal-mass-decrease}
m_{\mathrm{ADM}}(\tilde g)=m_{\mathrm{ADM}}(g)-\frac{1}{2(n-1)\omega_{n-1}}\int_{\mathbb{R}^n}R_g\varphi\,dV_g\leq m_{\mathrm{ADM}}(g).
\end{equation}
\end{lemma}
\begin{proof}
Write $\varphi=1+v$ and set $c_n=4(n-1)/(n-2)$. Equation \eqref{ch15:equation:conformal-factor-equation} becomes $-c_n\Delta_gv=-R_g(1+v)$. Choose $q>n$ and a nonexceptional decay weight $\delta_B\in(2-n,0)$ with $\tau+\delta_B>0$, so that the source space is admissible. By Bartnik's weighted $L^q$ isomorphism, the map
\begin{equation*}
T(v)=(-c_n\Delta_g)^{-1}\bigl(-R_g(1+v)\bigr)
\end{equation*}
is defined on $W^{2,q}_{\delta_B}(\mathbb R^n)$. Multiplication by $R_g$ has operator norm at most $C\varepsilon$ between the corresponding weighted spaces because $|R_g|\le C\varepsilon\langle x\rangle^{-\tau-2}$. Hence $T$ is a contraction of a sufficiently small ball and has a unique fixed point $v$ satisfying $\|v\|_{W^{2,q}_{\delta_B}}\le C\varepsilon$. Since $q>n$, the weighted Sobolev--Morrey embedding yields $\sup|v|\le C\varepsilon$ and local $C^{1,\alpha}$ control; Schauder estimates then give $v\in C^{2,\alpha}$. In particular, we obtain $\frac12\le\varphi\le\frac32$ after decreasing $\varepsilon$.

Since $R_g(1+v)\in L^1$ and has order $\varepsilon r^{-\tau-2}$ with $\tau>n-2$, its decay is faster than $r^{-n}$. We rewrite the equation as
\begin{equation*}
\Delta_\delta v=c_n^{-1}R_g(1+v)-(\Delta_g-\Delta_\delta)v .
\end{equation*}
The weighted Schauder estimates give $v=O(r^{\delta_B})$. They also give $Dv=O(r^{\delta_B-1})$ and $D^2v=O(r^{\delta_B-2})$. Together with $h=O(r^{-\tau})$, these bounds show that the additional source is $O(\varepsilon r^{\delta_B-\tau-2})$. Both source terms are therefore integrable and decay faster than $r^{-n}$. The Newtonian-potential expansion, its weighted Schauder derivative estimate, and the absence of slower homogeneous modes in the chosen nonexceptional weighted space consequently yield
\begin{equation}\label{ch15:equation:conformal-dipole}
v=A r^{2-n}+o(r^{2-n}),\qquad \nabla v=-(n-2)A r^{1-n}\nu+o(r^{1-n}).
\end{equation}
Integrating \eqref{ch15:equation:conformal-factor-equation} over large balls yields
\begin{equation*}
A=-\frac{1}{4(n-1)\omega_{n-1}}\int_{\mathbb R^n}R_g\varphi\,dV_g\le0.
\end{equation*}
The conformal scalar curvature formula yields $R_{\tilde g}=\varphi^{-(n+2)/(n-2)}(-c_n\Delta_g\varphi+R_g\varphi)=0$.

For the mass, with $\tilde g=\varphi^{4/(n-2)}g$:
\begin{equation*}
\partial_j\tilde g_{ij}-\partial_i\tilde g_{jj}
=(\partial_jg_{ij}-\partial_ig_{jj})-c_n\partial_iv
+\mathcal O(|v||\partial h|+|h||\partial v|+|v||\partial v|).
\end{equation*}
The error has order $\mathcal O(r^{1-n-\tau}+r^{3-2n})$, whose sphere flux tends to zero. Therefore
\begin{equation*}
m_{\mathrm{ADM}}(\tilde g)=m_{\mathrm{ADM}}(g)+2A,
\end{equation*}
which proves \eqref{ch15:equation:conformal-mass-decrease}. Finally, we write $\tilde g-\delta=(\varphi^{4/(n-2)}-1)g+h$. The expansion \eqref{ch15:equation:conformal-dipole} and the derivative estimate then give the stated $C^{2,\alpha}_{\tau'}$ bound.
\end{proof}
\begin{remark}\label{ch15:remark:conformal-reduction-method}
The conformal scalar-curvature equation and scalar-flat conformal deformations are standard \cite{ch15:Lee1987}. The fixed-point calculation above supplies the explicit dipole normalization and the exact mass relation \eqref{ch15:equation:conformal-mass-decrease} used in our setting.
\end{remark}
 
Near Euclidean space, the harmonic gauge provides a complementary coercivity argument for the ADM flux. Its quadratic terms have a favorable sign after the smallness of the metric perturbation absorbs every higher-order contribution.

\begin{theorem}\label{ch15:theorem:perturbative-pmt}
For $n\geq3,\ \tau>\frac{n-2}{2},\ \alpha\in(0,1)$, there exists $\varepsilon_0=\varepsilon_0(n,\tau,\alpha)>0$ with the following property. Let $g=\delta+h$ be a complete Riemannian metric on $\mathbb{R}^n$ with integrable nonnegative scalar curvature and with $\|h\|_{C^{2,\alpha}_\tau}\leq\varepsilon_0$. Then $m_{\mathrm{ADM}}(g)\geq0$; moreover $m_{\mathrm{ADM}}(g)=0$ implies $(\mathbb{R}^n,g)$ is isometric to $(\mathbb{R}^n,\delta)$.
\end{theorem}
\begin{remark}\label{ch15:remark:perturbative-quadratic-method}
For sufficiently small perturbations in harmonic coordinates, the integrated quadratic terms in the ADM flux have a coercive sign. Bartnik's Theorem 5.2 treats small perturbations in dimension three \cite[Theorem 5.2]{ch15:Bartnik1986}. The expansion below derives the corresponding coercivity and rigidity calculation in every dimension. In the harmonic chart furnished by Bartnik's weighted elliptic theory \cite{ch15:Bartnik1986}, the divergence term $V_2$ has zero ADM flux, and the gauge condition converts the divergence of $h$ into a positive trace-gradient contribution. When the mass vanishes, the resulting estimate forces $\partial h$ to vanish. Burkhardt-Guim's continuous-metric perturbation theory \cite{ch16:BurkhardtGuim2026} addresses continuous metrics through Ricci-flow weak curvature.
\end{remark}

\begin{proof}[Proof of Theorem \ref{ch15:theorem:perturbative-pmt}]
Constants $C$ depend only on $n,\tau,\alpha$ and may change from line to line; set $c_n'=2(n-1)\omega_{n-1}$.

\medskip
We first use the harmonic gauge.

\noindent By Lemma \ref{ch15:lemma:global-harmonic-gauge} we may replace $g$ by $g'=\delta+h'$ in global harmonic coordinates, with $\|h'\|_{C^{2,\alpha}_{\tau'}}\leq C\varepsilon$ for some $\tau'>\frac{n-2}{2}$, while preserving the ADM mass and the nonnegativity of scalar curvature; write $g'$ again as $g$, its scalar curvature as $R_g$, and $\tau'$ again as $\tau$.

\medskip
Next, we express the mass as a curvature integral.

\noindent Decreasing $\varepsilon_0$ if necessary, we may assume $\|h\|_{C^2}\leq\frac12$, so that Lemma \ref{ch15:lemma:scalar-curvature-quadratic-expansion} applies with constants depending only on $n$. This lemma yields the exact scalar-curvature decomposition. Integrating \eqref{ch15:equation:scalar-expansion} over $B_R$ and letting $R\to\infty$ yields
\begin{equation}\label{ch15:equation:perturbative-mass-identity}
m_{\mathrm{ADM}}(g)=\frac1{c_n'}\int_{\mathbb{R}^n}\bigl(R_g-Q_2-Q_{\geq3}\bigr)\,dx,
\end{equation}
because the flux of the linear part $\partial_jh_{ij}-\partial_ih_{jj}$ tends to $c_n'm_{\mathrm{ADM}}(g)$, and division by $c_n'$ yields the displayed normalization by Definition \ref{ch15:defn:adm-mass} and Lemma \ref{ch15:lemma:adm-chart-invariance}, the flux of $V_2$ vanishes as $\mathcal{O}\bigl(\varepsilon^{2}R^{\,n-2-2\tau}\bigr)$ since $2\tau>n-2$, and the integrals of $Q_2$ and $Q_{\geq3}$ converge by $\partial h=\mathcal{O}\bigl(\varepsilon\langle x\rangle^{-\tau-1}\bigr)$.

\medskip
We then establish the sign estimate.

\noindent Expanding the harmonic condition \eqref{ch15:equation:global-harmonic-condition} with $\sqrt g\,g^{jl}=\delta^{jl}-h_{jl}+\frac12\delta^{jl}\operatorname{tr}h+\mathcal{O}(|h|^{2})$ yields
\begin{equation*}
\partial_jh_{ij}=\tfrac12\partial_i\operatorname{tr}h+e_{ij},\qquad |e|\leq C|h||\partial h|,
\end{equation*}
hence
\begin{equation}\label{ch15:equation:div-harmonic-square}
\|\partial_jh_{ij}\|_{L^2}^{2}=\tfrac14\|\nabla\operatorname{tr}h\|_{L^2}^{2}+\langle\nabla\operatorname{tr}h,e\rangle_{L^2}+\|e\|_{L^2}^{2},\qquad \|e\|_{L^2}\leq C\varepsilon\|\partial h\|_{L^2}.
\end{equation}
Substituting \eqref{ch15:equation:q-two-integrated} and \eqref{ch15:equation:div-harmonic-square} into \eqref{ch15:equation:perturbative-mass-identity} yields
\begin{equation*}
\begin{aligned}
m_{\mathrm{ADM}}(g)=\frac1{c_n'}\Bigg(&\int_{\mathbb{R}^n}R_g\,dx
+\tfrac14\|\partial h\|_{L^2}^{2}
+\tfrac18\|\nabla\operatorname{tr}h\|_{L^2}^{2}\\
&-\tfrac12\langle\nabla\operatorname{tr}h,e\rangle_{L^2}
-\tfrac12\|e\|_{L^2}^{2}
-\int_{\mathbb{R}^n}Q_{\geq3}\,dx\Bigg).
\end{aligned}
\end{equation*}
Young's inequality $\frac12|\langle\nabla\operatorname{tr}h,e\rangle_{L^2}|\leq\frac18\|\nabla\operatorname{tr}h\|_{L^2}^{2}+\frac12\|e\|_{L^2}^{2}$ absorbs the mixed term, and $\|e\|_{L^2}^{2}\leq C\varepsilon^{2}\|\partial h\|_{L^2}^{2}$ together with $|\int Q_{\geq3}|\leq C\varepsilon\|\partial h\|_{L^2}^{2}$ yields
\begin{equation}\label{ch15:equation:perturbative-lower-bound}
m_{\mathrm{ADM}}(g)\geq \frac1{c_n'}\Bigl(\tfrac14-C\varepsilon\Bigr)\|\partial h\|_{L^2}^{2}\geq0
\end{equation}
for $\varepsilon$ sufficiently small.

\medskip
Finally, we analyze the equality case and prove rigidity.

\noindent If $m_{\mathrm{ADM}}(g)=0$, then \eqref{ch15:equation:perturbative-lower-bound} yields $\partial h\equiv0$ on $\mathbb{R}^n$; hence $h$ is constant, and $h\equiv0$ by decay. Therefore $g'=\delta$, and the original metric satisfies $g=\Psi^{*}\delta$ for the diffeomorphism $\Psi$ of Step 1, hence $(\mathbb{R}^n,g)$ is isometric to $(\mathbb{R}^n,\delta)$.
\end{proof}
\section{Positive Mass Theorem for Manifolds with Compact Hypersurface Singularities}
\label{ch15:section:singular-pmt}
The singularities are treated with the double-layer exponential cutoff of Definition \ref{ch15:defn:double-layer-exponential-truncation}. The weak regularization hypotheses allow the Ricci curvature of the regularized metric to deteriorate at the rate $O(\epsilon)$. On a fixed compact core, the negative curvature contribution is confined to the singular layer and cutoff collar; on the end, an integrable Gaussian estimate controls the corresponding error. The diagonal limit $\epsilon_j\to0$ and $R_j\to\infty$ is used in the rigidity arguments.
\subsection{Analytic Framework for Singular Manifolds}
\label{ch15:subsection:analytic-framework-singularities}
The singular setting separates a smooth asymptotic end, a regular open domain, and a compact hypersurface across which only continuous metric regularity is available.
\begin{definition}\label{ch15:defn:singular-asymptotically-flat-general}
An $n$-dimensional smooth manifold $M^n$ equipped with a continuous Riemannian metric $g$ is called asymptotically flat with compact closed hypersurface singularities if:
\begin{itemize}
\item[(i)] $M$ is connected, and the continuous metric $g$ induces a complete length metric on $M$;
\item[(ii)] there is a compact singular set $\Sigma=\bigcup_{i=1}^k\mathcal H_i$, a finite union of mutually disjoint compact closed two-sided hypersurfaces, such that $g$ is smooth on $M^n\setminus\Sigma$;
\item[(iii)] there are a compact set $K\supset\Sigma$ and a diffeomorphism $\Phi:M\setminus K\to\mathbb R^n\setminus\overline{B_{R_0}}$ onto one asymptotically flat end;
\item[(iv)] in this chart the metric satisfies the asymptotic decay in Definition \ref{ch15:defn:asymptotically-flat-manifold} with exponent $\tau>(n-2)/2$;
\item[(v)] the scalar curvature satisfies $R_g\in L^1(M^n\setminus\Sigma)$;
\item[(vi)] the metric extends across $\Sigma$ as a continuous positive-definite metric: $g\in C^0(M^n)\cap C^\infty(M^n\setminus\Sigma)$.
\end{itemize}
A component $\mathcal H_i$ is essential if a $C^2$ extension fails across at least one of its points, and removable if a $C^2$ extension exists across every point of that component.
\end{definition}
\begin{remark}\label{ch15:remark:background-delta-domain}
Let $\delta$ be a smooth complete background metric on $M^n$ equal to the Euclidean metric on the asymptotic end. Continuity on compact sets and asymptotic flatness give constants $0<c_0\le C_0$ such that $c_0\delta\le g\le C_0\delta$ globally. Since $0\le\psi_{\epsilon,R}\le1$, the convex combination satisfies
\begin{equation*}
\min\{1,c_0\}\delta\le g_{\epsilon,R}\le\max\{1,C_0\}\delta,
\end{equation*}
Consequently, every regularized metric is complete. The regularized metrics below are globally smooth once the truncation vanishes on a neighborhood of $\Sigma$; the cutoff transitions glue smoothly, and the metric equals $\delta$ on that neighborhood.
\end{remark}
\begin{definition}\label{ch15:defn:regularized-metric}
Let $\delta$ be a fixed smooth background metric agreeing with the Euclidean metric on the asymptotic end. On $M^n\setminus\Sigma$, define
\begin{equation}\label{ch15:equation:reg-metric}
g_{\epsilon,R}=\psi_{\epsilon,R}^2g+(1-\psi_{\epsilon,R}^2)\delta.
\end{equation}
Since $\psi_{\epsilon,R}=0$ on a neighborhood of $\Sigma$, we extend $g_{\epsilon,R}$ across $\Sigma$ by $\delta$ in the original smooth structure of $M$.
\end{definition}

\subsection{A Criterion for Harmonic Compactness}
Local elliptic compactness and a uniform end normalization together determine when regularized harmonic functions have a usable limit.
\begin{lemma}\label{ch15:lemma:harmonic-compactness-criterion}
Let $g_{\epsilon,R}$ be a regularized family as in \eqref{ch15:equation:reg-metric}. Suppose that for every compact subset $A\subset M^n\setminus\Sigma$ there exist a neighborhood $U_A\Subset M^n\setminus\Sigma$ and a constant $C_A>0$ such that, for all sufficiently small $\epsilon$ and all sufficiently large $R$:
\begin{equation}\label{ch15:equation:uniform-local-harmonic-bound}
\|u_{i,\epsilon,R}\|_{L^2(U_A)}+\|\nabla_{g_{\epsilon,R}}u_{i,\epsilon,R}\|_{L^2(U_A)}\leq C_A.
\end{equation}
Suppose, in addition, that on a fixed end $M^n\setminus K$ the functions are normalized by
\begin{equation}\label{ch15:equation:uniform-end-normalization}
u_{i,\epsilon,R}=x_i+o(r),\qquad
\nabla_{g_{\epsilon,R}}u_{i,\epsilon,R}=e_i+o(1),\qquad r\to\infty,
\end{equation}
uniformly along the parameters under consideration. Then the family admits a double subsequence converging in $C^{1,\alpha}_{\mathrm{loc}}(M^n\setminus\Sigma)$ for some $\alpha>0$ and weakly in $W^{2,2}_{\mathrm{loc}}(M^n\setminus\Sigma)$ to harmonic limit functions with the same end normalization.
\end{lemma}
\begin{proof}
We begin by exhausting $M^n\setminus\Sigma$ with compact subsets
\begin{equation}\label{ch15:equation:compact-exhaustion}
A_1\Subset A_2\Subset A_3\Subset\cdots\Subset M^n\setminus\Sigma,
\qquad \bigcup_{m=1}^{\infty}A_m=M^n\setminus\Sigma.
\end{equation}
For each $m$, the local bound \eqref{ch15:equation:uniform-local-harmonic-bound} applies on a slightly larger neighborhood $U_m$ of $A_m$. On this fixed neighborhood, the metrics $g_{\epsilon,R}\to g$ in $C^1$ and the highest-order coefficients converge uniformly, while all coefficients of $\Delta_{g_{\epsilon,R}}$ remain uniformly bounded.

Interior $W^{2,p}$ estimates improve \eqref{ch15:equation:uniform-local-harmonic-bound} to a uniform $W^{2,p}(V_m)$ bound on every smaller open set $V_m\Subset U_m$, for any fixed $p>n$. Rellich compactness and Morrey embedding supply a subsequence converging in $C^{1,\alpha}(\overline V_m)$ for some $\alpha>0$ and weakly in $W^{2,2}(V_m)$. A diagonal argument over the exhaustion \eqref{ch15:equation:compact-exhaustion} produces sequences $\epsilon_j\to0$ and $R_j\to\infty$, together with limit functions $u_i$ such that
\begin{equation*}
u_{i,\epsilon_j,R_j}\to u_i\quad\text{in }C^{1,\alpha}_{\mathrm{loc}}(M^n\setminus\Sigma)
\quad\text{and weakly in }W^{2,2}_{\mathrm{loc}}(M^n\setminus\Sigma).
\end{equation*}
The limit is harmonic because, for every smooth compactly supported test function $\eta$ on $M^n\setminus\Sigma$:
\begin{equation*}
\int_{M^n}\langle\nabla_g u_i,\nabla_g\eta\rangle_g\,dV_g
=\lim_{j\to\infty}\int_{M^n}\langle\nabla_g u_{i,\epsilon_j,R_j},\nabla_g\eta\rangle_g\,dV_g=0;
\end{equation*}
elliptic regularity then upgrades the weak harmonicity to the classical equation $\Delta_gu_i=0$. The uniform function and gradient normalizations in \eqref{ch15:equation:uniform-end-normalization} pass to the limit.
\end{proof}

\subsection{Local Bounds from Weighted Energy}
On a fixed compact region, the weight is bounded above and below, and hence weighted energy yields ordinary local Sobolev control.
\begin{lemma}\label{ch15:lemma:local-bounds-transfer}
Let $A\Subset M^n\setminus\Sigma$, and let $U\Subset M^n\setminus\Sigma$ be a neighborhood of $A$ whose closure is disjoint from $\Sigma$. Suppose that
\begin{equation}\label{ch15:equation:weighted-family-bound}
\sup_{\epsilon,R}\|u_{i,\epsilon,R}\|_{H^1_{-\delta}(M^n,g_{\epsilon,R})}\leq C_A
\end{equation}
for some fixed $\delta\in\mathbb{R}$. Then the uniform local bound \eqref{ch15:equation:uniform-local-harmonic-bound} in Lemma \ref{ch15:lemma:harmonic-compactness-criterion} holds on $A$, with a constant depending only on $C_A$, the parameter $\delta$, and the compact set $U$.
\end{lemma}
\begin{proof}
The weight $\sigma$ is a continuous positive function. On the compact set $\overline U$ it therefore satisfies
\begin{equation}\label{ch15:equation:weight-two-sided}
0<c_U\leq\sigma(p)\leq C_U<\infty,\qquad p\in\overline U.
\end{equation}
For a function $u=u_{i,\epsilon,R}$, \eqref{ch15:equation:weight-two-sided} yields
\begin{equation*}
\int_U |u|^2\,dV_{g_{\epsilon,R}}
\leq C(U,\delta)\int_U |u|^2\sigma^{-2\delta}\,dV_{g_{\epsilon,R}}
\leq C(U,\delta)\|u\|_{L^2_{-\delta}(M^n,g_{\epsilon,R})}^2.
\end{equation*}
Similarly, we have
\begin{equation*}
\int_U |\nabla_{g_{\epsilon,R}}u|^2\,dV_{g_{\epsilon,R}}
\leq C(U,\delta)\int_U |\nabla_{g_{\epsilon,R}}u|^2\sigma^{-2(\delta-1)}\,dV_{g_{\epsilon,R}}.
\end{equation*}
Taking square roots and adding the two inequalities shows that the weighted norm controls the unweighted $H^1(U)$ norm. The uniform bound \eqref{ch15:equation:weighted-family-bound} therefore implies \eqref{ch15:equation:uniform-local-harmonic-bound} on the fixed compact set.
\end{proof}

\begin{definition}\label{ch15:defn:uniform-harmonic-compactness}
The regularized family \eqref{ch15:equation:reg-metric} is said to satisfy the \textit{uniform harmonic compactness hypothesis} if the modified harmonic functions $u_{i,\epsilon,R}$ of $g_{\epsilon,R}$, normalized by $u_{i,\epsilon,R}(p_0)=0$ at a fixed base point $p_0\in M^n\setminus\Sigma$, obey the following three conditions with constants independent of $\epsilon$ and $R$:
\begin{itemize}
\item[(a)] the uniform quantitative end asymptotics: there exist $s>(n-2)/2$ and $0<\eta<s-(n-2)/2$ such that, uniformly in $\epsilon$ and $R$:
\begin{equation}\label{ch15:equation:uniform-end-asymptotics-def}
\begin{aligned}
u_{i,\epsilon,R}&=x_i+c_{i,\epsilon,R}+O(r^{1-s+\eta}),\\
\nabla_{g_{\epsilon,R}}u_{i,\epsilon,R}&=e_i+O(r^{-s+\eta}),\\
\nabla_{g_{\epsilon,R}}^2u_{i,\epsilon,R}&=O(r^{-s-1+\eta})\qquad (r\to\infty);
\end{aligned}
\end{equation}
where $\sup_{\epsilon,R,i}|c_{i,\epsilon,R}|<\infty$.
\item[(b)] the uniform local bounds \eqref{ch15:equation:uniform-local-harmonic-bound} on a fixed neighborhood of every compact subset of $M^n\setminus\Sigma$;
\item[(c)] the uniform energy bound
\begin{equation}\label{ch15:equation:uniform-core-energy}
\int_{\widetilde K}\sum_{i=1}^n|\nabla_{g_{\epsilon,R}}u_{i,\epsilon,R}|^2\,dV_{g_{\epsilon,R}}\le C
\end{equation}
on a fixed compact neighborhood $\widetilde K$ of $K\cup\Sigma$.
\end{itemize}
\end{definition}
\begin{remark}\label{ch15:remark:uniform-compactness-constants}
The bounded additive constants make the end expansion compatible with the fixed-basepoint normalization; they affect neither gradients, Hessians, nor fluxes. Equivalently, one may replace $x_i$ by $x_i-x_i(p_0)$ in the expansion.
\end{remark}
\begin{lemma}\label{ch15:lemma:uniform-gradient-energy}
Let $g_{\epsilon,R}$ be the regularized metric \eqref{ch15:equation:reg-metric} and let $u_{i,\epsilon,R}$ be modified harmonic functions normalized by subtracting their value at a fixed base point $p_0\in M^n\setminus\Sigma$, satisfying the uniform end asymptotics \textup{(a)} of Definition \ref{ch15:defn:uniform-harmonic-compactness}. There is a constant $C>0$ independent of $\epsilon$ and $R$ such that
\begin{equation}\label{ch15:equation:uniform-gradient-energy}
\int_{B_R}\sum_{i=1}^n|\nabla_{g_{\epsilon,R}}u_{i,\epsilon,R}|^2\,dV_{g_{\epsilon,R}}
\le C R^n.
\end{equation}
\end{lemma}
\begin{proof}
Fix $i$ and write $u=u_{i,\epsilon,R}$. Choose a radial cutoff $\eta$ with $\eta\equiv1$ on $B_{R/2}$, and $\operatorname{supp}\eta\subset B_R$, and $|\nabla\eta|\le C/R$. Multiplying $\Delta_{g_{\epsilon,R}}u=0$ by $\eta^2u$ and integrating by parts yields
\begin{equation*}
\int\eta^2|\nabla u|^2\,dV
=-2\int\eta u\langle\nabla\eta,\nabla u\rangle\,dV.
\end{equation*}
The Cauchy--Schwarz inequality and Young's inequality bound the right-hand side by
\begin{equation*}
\frac12\int\eta^2|\nabla u|^2\,dV
+C\int|\nabla\eta|^2u^2\,dV.
\end{equation*}
Only the cutoff annulus enters the Caccioppoli error. By the uniform end asymptotics, the bounded additive constants, and the fixed-basepoint normalization, we obtain $|u|\le CR$ on $B_R\setminus B_{R/2}$, with $C$ independent of $\epsilon$ and the outer regularization parameter. Consequently, we obtain
\begin{equation*}
\int_{B_{R/2}}|\nabla u|^2\,dV
\le \frac{C}{R^2}\int_{B_R\setminus B_{R/2}}u^2\,dV
\le C R^n.
\end{equation*}
Replacing $R$ by $2R$ yields \eqref{ch15:equation:uniform-gradient-energy}. Summing over $i$ changes only the constant.
\end{proof}
\begin{lemma}\label{ch15:lemma:local-compactness-regularized-harmonic}
Assume the uniform harmonic compactness hypothesis of Definition \ref{ch15:defn:uniform-harmonic-compactness}. For every compact subset $A\subset M^n\setminus\Sigma$ and every $p<\infty$, the normalized functions $u_{i,\epsilon,R}$ are bounded in $W^{2,p}(A)$, uniformly for all sufficiently small $\epsilon$ and all sufficiently large $R$. Every double sequence has a subsequence converging in $C^{1,\alpha}_{\mathrm{loc}}(M^n\setminus\Sigma)$ for some $\alpha>0$ and weakly in $W^{2,2}_{\mathrm{loc}}(M^n\setminus\Sigma)$ to harmonic functions on $M^n\setminus\Sigma$. After passage to a further subsequence, the limit functions also inherit the function and gradient end normalization in Definition \ref{ch15:defn:uniform-harmonic-compactness}(a).
\end{lemma}
\begin{proof}
We fix $A\Subset M^n\setminus\Sigma$ and a relatively compact neighborhood $U\Subset M^n\setminus\Sigma$ of $A$. For all sufficiently small $\epsilon$ the singular layer $\mathcal H_{2\epsilon}$ is disjoint from $U$, and on $U$ the regularized metric reads $g_{\epsilon,R}=g+(1-\varphi_R^2)(\delta-g)$, where $0\le1-\varphi_R^2\le2R^{-3}$ pointwise. Lemma \ref{ch15:lemma:truncation-gradient-integral} yields $|\nabla_g\varphi_R|\le CR^{-3/2}$, and direct differentiation of Definition \ref{ch15:defn:exponential-truncation} yields $|\nabla_g^2\varphi_R|\le C$ uniformly. Hence $g_{\epsilon,R}\to g$ in $C^1(U)$ as $R\to\infty$, uniformly in $\epsilon$. In harmonic coordinates for the fixed smooth metric $g$, the highest-order coefficients $g_{\epsilon,R}^{ij}$ are uniformly elliptic and converge uniformly to $g^{ij}$, while all coefficients of the operator $\Delta_{g_{\epsilon,R}}$ are uniformly bounded.

Definition \ref{ch15:defn:uniform-harmonic-compactness}(b) yields a uniform $H^1(U)$ bound. The interior $W^{2,p}$ estimates for uniformly elliptic equations with continuous highest-order coefficients and bounded lower-order coefficients \cite{ch11:Gilbarg1983} therefore give a uniform $W^{2,p}(A)$ bound for every $p<\infty$. Taking $p>n$ and using the compact Sobolev embedding yield a subsequence converging in $C^{1,\alpha}(A)$ for some $\alpha>0$ and weakly in $W^{2,2}(A)$. A diagonal argument over an exhaustion of $M^n\setminus\Sigma$ yields the stated local convergence. The limiting functions satisfy $\Delta_g u_i=0$ in the weak sense and are smooth harmonic functions by elliptic regularity for the fixed smooth metric $g$. The additive constants in Definition \ref{ch15:defn:uniform-harmonic-compactness}(a) are bounded and hence converge after passage to another subsequence. The uniform function and gradient error bounds then pass to pointwise limits at each fixed point of the end.
\end{proof}

\begin{definition}\label{ch15:defn:singular-layer-flux-condition}
A regularized family satisfies the singular-layer flux condition if
\begin{equation}
\label{ch15:equation:singular-layer-flux-condition}
\lim_{\epsilon\to0}\limsup_{R\to\infty}\int_{\mathcal H_{2\epsilon}}\chi_\epsilon\,
\big|\big\langle\nabla_{g_{\epsilon,R}}\chi_\epsilon,\nabla_{g_{\epsilon,R}}f_{\epsilon,R}\big\rangle_{g_{\epsilon,R}}\big|\,dV_{g_{\epsilon,R}}=0,
\quad f_{\epsilon,R}:=\sum_i|\nabla_{g_{\epsilon,R}}u_{i,\epsilon,R}|^2;
\end{equation}

\end{definition}

\subsection{Diagonal Bochner Error Estimates}
\label{ch15:section:diagonal-bochner-errors}
Here we derive the quantitative error decomposition and select the diagonal sequence used in our singular limiting arguments.
\begin{lemma}\label{ch15:lemma:diagonal-bochner-error-decomposition}
Let $g_{\epsilon,R}$ be a regularized family satisfying the uniform harmonic compactness hypothesis of Definition \ref{ch15:defn:uniform-harmonic-compactness}. For each fixed $(\epsilon,R)$, exhaust the harmonic region by regular coordinate balls $B'$. The error $E_{\epsilon,R}$ in the resulting exhausted truncated Bochner identity can be written
\begin{equation*}
E_{\epsilon,R}=E^{\infty}_{\epsilon,R}+E^{\Sigma}_{\epsilon,R}+E^{\partial}_{\epsilon,R},
\end{equation*}
where $E^\infty_{\epsilon,R}$ arises from the infinity-truncation region; the term $E^\Sigma_{\epsilon,R}$ arises from the singular layer $\mathcal H_{2\epsilon}$; and $E^\partial_{\epsilon,R}$ measures the error caused by replacing the truncated boundary flux by the ADM flux. Moreover:
\begin{enumerate}
\item $E^\infty_{\epsilon,R}=O(R^{-9/4})$ as $R\to\infty$, uniformly in $\epsilon$;
\item $\lim_{\epsilon\to0}\limsup_{R\to\infty}|E^\Sigma_{\epsilon,R}|=0$ under \eqref{ch15:equation:singular-layer-flux-condition};
\item the fixed-$(\epsilon,R)$ exhaustion yields $E^\partial_{\epsilon,R}=O(R^{-3})$, uniformly in $\epsilon$, and hence $E^\partial_{\epsilon,R}\to0$ as $R\to\infty$.
\end{enumerate}
\end{lemma}
\begin{proof}
We put $F=F_{\epsilon,R}$ and write $H_{\epsilon,R}$ for the summed Hessian--Ricci integrand. For every regular ball $B'$ in the harmonic chart of the fixed metric $g_{\epsilon,R}$, integration by parts yields
\begin{equation*}
\begin{aligned}
\int_{B'}\psi_{\epsilon,R}^2H_{\epsilon,R}\,dV_{g_{\epsilon,R}}
={}&\frac12\int_{\partial B'}\psi_{\epsilon,R}^2\partial_\nu F\,dA\\
&-\int_{B'}\psi_{\epsilon,R}\langle\nabla\psi_{\epsilon,R},\nabla F\rangle_{g_{\epsilon,R}}\,dV_{g_{\epsilon,R}} .
\end{aligned}
\end{equation*}
Define the finite-exhaustion boundary error by
\begin{equation*}
E^\partial_{\epsilon,R}(B'):=\admfactor\,m_{\mathrm{ADM}}(g_{\epsilon,R})
-\frac12\int_{\partial B'}\psi_{\epsilon,R}^2\partial_\nu F\,dA.
\end{equation*}
The product rule splits the remaining cross term. Since $\nabla\varphi_R$ vanishes on the fixed singular collar, set
\begin{equation*}
E^\Sigma_{\epsilon,R}:=\int_{\mathcal H_{2\epsilon}}\chi_\epsilon
\langle\nabla\chi_\epsilon,\nabla F\rangle_{g_{\epsilon,R}}\,dV_{g_{\epsilon,R}},
\end{equation*}
and
\begin{equation*}
E^\infty_{\epsilon,R}(B'):=\int_{B'}\chi_\epsilon^2\varphi_R
\langle\nabla\varphi_R,\nabla F\rangle_{g_{\epsilon,R}}\,dV_{g_{\epsilon,R}} .
\end{equation*}
With these sign conventions, the exact finite-ball decomposition is
\begin{equation*}
\admfactor\,m_{\mathrm{ADM}}(g_{\epsilon,R})
=\int_{B'}\psi_{\epsilon,R}^2H_{\epsilon,R}\,dV_{g_{\epsilon,R}}
+E^\infty_{\epsilon,R}(B')+E^\Sigma_{\epsilon,R}+E^\partial_{\epsilon,R}(B').
\end{equation*}

The support of $\nabla\varphi_R$ is contained in the union of one fixed compact annulus disjoint from $\Sigma$ and the asymptotic end. On that annulus, local elliptic estimates bound $\nabla F_{\epsilon,R}$ uniformly. On the end, the uniform gradient and Hessian asymptotics give $|\nabla F_{\epsilon,R}|=O(r^{-s-1+\eta})$, whose squared integral converges uniformly because $2s-2\eta>n-2$. Hence the $L^2$ norm of $\nabla F_{\epsilon,R}$ on $\operatorname{supp}\nabla\varphi_R$ is bounded uniformly. Uniform equivalence of the metrics and Lemma \ref{ch15:lemma:truncation-gradient-integral} imply that $E^\infty_{\epsilon,R}(B')$ converges as $B'$ exhausts the harmonic region. Its limit, denoted by $E^\infty_{\epsilon,R}$, satisfies
\begin{equation*}
|E^\infty_{\epsilon,R}|
\le C\|\nabla\varphi_R\|_{L^2}\|\nabla F_{\epsilon,R}\|_{L^2(\operatorname{supp}\nabla\varphi_R)}
\le CR^{-9/4},
\end{equation*}
uniformly in $\epsilon$. The singular integral is independent of $B'$ once the ball contains $\mathcal H_{2\epsilon}$; its value is exactly the quantity controlled by \eqref{ch15:equation:singular-layer-flux-condition}.

For the boundary term, put
\begin{equation*}
a_R=1-R^{-3},\qquad
\mu_{\epsilon,R}=\admfactor\,m_{\mathrm{ADM}}(g_{\epsilon,R}).
\end{equation*}
Lemma \ref{ch15:lemma:sharp-mass-identity}, applied to the fixed metric $g_{\epsilon,R}$, yields
\begin{equation*}
\frac12\int_{\partial B'}\partial_\nu F\,dA\longrightarrow\mu_{\epsilon,R}
\qquad\text{as }B'\text{ exhausts the harmonic region}.
\end{equation*}
On the asymptotic end $\chi_\epsilon\equiv1$ and $\varphi_R\to a_R$, which implies convergence of the truncated boundary flux to $a_R^2\mu_{\epsilon,R}$. Consequently, the exhaustion limit satisfies
\begin{equation*}
E^\partial_{\epsilon,R}(B')\longrightarrow(1-a_R^2)\mu_{\epsilon,R}.
\end{equation*}
Denote this fixed-$(\epsilon,R)$ exhaustion limit by $E^\partial_{\epsilon,R}$. In the fixed asymptotic chart, $g_{\epsilon,R}-\delta=\varphi_R^2(g-\delta)$, and $\varphi_R^2-a_R^2$ has zero ADM flux because it is compactly supported or exponentially decaying. Direct evaluation therefore yields $m_{\mathrm{ADM}}(g_{\epsilon,R})=a_R^2m_{\mathrm{ADM}}(g)$, and hence
\begin{equation*}
E^\partial_{\epsilon,R}
=(1-a_R^2)\admfactor\,m_{\mathrm{ADM}}(g_{\epsilon,R})
=\admfactor\,a_R^2(1-a_R^2)m_{\mathrm{ADM}}(g)
=O(R^{-3}),
\end{equation*}
uniformly in $\epsilon$. Passing to the same exhaustion limit in the finite-ball decomposition proves the three-term formula and all three estimates.
\end{proof}
\begin{definition}\label{ch15:defn:regularized-trace-remainder}
For the regularized family $g_{\epsilon,R}$ and its modified harmonic functions $u_{i,\epsilon,R}$, the regularized trace remainder is
\begin{equation}\label{ch15:equation:theta-regularized-def}
\Theta_{\epsilon,R}:=\sum_i\operatorname{Ric}_{g_{\epsilon,R}}(\nabla u_{i,\epsilon,R},\nabla u_{i,\epsilon,R})-R_{g_{\epsilon,R}}.
\end{equation}
\end{definition}

\begin{definition}\label{ch15:defn:limit-trace-remainder}
Let $u_i$ be harmonic limits on $M\setminus\Sigma$ supplied by the compactness argument, and let $\bar g$ be the assumed $C^2$ extension. Before proving smooth removability, define
\begin{equation*}
\Theta_\infty:=\sum_i\operatorname{Ric}_{\bar g}
(\nabla_{\bar g}u_i,\nabla_{\bar g}u_i)-R_{\bar g}
\qquad\text{on }M\setminus\Sigma.
\end{equation*}
All integrals of $\Theta_\infty$ over $M$ are understood as integrals over the regular domain, equivalently as integrals of an $L^1$ extension after assigning arbitrary values on the null set $\Sigma$. The convergence assumption in the scalar rigidity statement is $\psi_j^2\Theta_j\to\Theta_\infty$ in $L^1(M,dV_g)$.
\end{definition}

\begin{lemma}\label{ch15:lemma:trace-remainder-expansion}
Write $g_{\epsilon,R}=\delta+h_{\epsilon,R}$ on the end and set
\begin{equation*}
E_{i,\epsilon,R}=\nabla_{g_{\epsilon,R}}u_{i,\epsilon,R}-e_i.
\end{equation*}
Assume that, uniformly on the end, the inverse metric satisfies $g_{\epsilon,R}^{ij}-\delta^{ij}=O(r^{-\tau})$; the Ricci tensor satisfies $\operatorname{Ric}_{g_{\epsilon,R}}=O(r^{-\tau-2})$; and the harmonic error satisfies $E_{i,\epsilon,R}=O(r^{-s+\eta})$ for some $\eta>0$, where $s=\min(\tau,n-1)$. Then
\begin{equation*}
\begin{aligned}
\Theta_{\epsilon,R}
={}&\sum_{i,j}(\delta^{ij}-g_{\epsilon,R}^{ij})\operatorname{Ric}_{ij}\\
&+2\sum_i\operatorname{Ric}_{g_{\epsilon,R}}(e_i,E_{i,\epsilon,R})
+\sum_i\operatorname{Ric}_{g_{\epsilon,R}}(E_{i,\epsilon,R},E_{i,\epsilon,R}).
\end{aligned}
\end{equation*}
Set $s=\min(\tau,n-1)$. For these parameters, the three terms have the respective orders
\begin{equation}\label{ch15:equation:trace-remainder-three-orders}
O(r^{-2\tau-2}),\qquad O(r^{-\tau-s-2+\eta}),\qquad O(r^{-\tau-2s-2+2\eta})
\end{equation}
on the end.
\end{lemma}
\begin{proof}
The formula follows by substituting $\nabla u_i=e_i+E_i$ into
\begin{equation*}
\sum_i\operatorname{Ric}_{g_{\epsilon,R}}(\nabla u_i,\nabla u_i)-R_{g_{\epsilon,R}}
\end{equation*}
and using $R_{g_{\epsilon,R}}=g_{\epsilon,R}^{ij}\operatorname{Ric}_{ij}$. The first term is the trace defect caused by replacing the metric inverse by the Euclidean inverse. The second and third terms are linear and quadratic in the harmonic-coordinate error. Since
\begin{equation*}
g_{\epsilon,R}^{ij}-\delta^{ij}=O(r^{-\tau}),\qquad
\operatorname{Ric}_{g_{\epsilon,R}}=O(r^{-\tau-2}),\qquad
E_{i,\epsilon,R}=O(r^{-\min(\tau,n-1)+\eta}),
\end{equation*}
the orders in \eqref{ch15:equation:trace-remainder-three-orders} follow directly. All three are integrable when
\begin{equation*}
0<\eta<\min\left\{\tau+s-(n-2),\ \tfrac{\tau}{2}+s-\tfrac{n-2}{2}\right\},
\end{equation*}
because $2\tau>n-2,\ \tau+s>n-2,\ 2s>n-2$. In particular, the linear term is the slowest term when $\tau>n-1$.
\end{proof}

\subsection{Uniform Integrability of Scalar Remainders}
The trace remainder requires a separate integrable envelope before curvature terms can be passed through the regularization limit.
\begin{lemma}\label{ch15:lemma:scalar-remainder-integrability}
Assume that the regularized family has uniformly bounded Ricci and scalar curvatures on each fixed compact set, and that $\nabla_{g_{\epsilon,R}}u_{i,\epsilon,R}$ is uniformly bounded on each such set for every $i$. The latter gradient bound follows, in particular, from uniform harmonic compactness in Definition \ref{ch15:defn:uniform-harmonic-compactness}. On the asymptotic end, suppose that, uniformly in $(\epsilon,R)$:
\begin{equation}\label{ch15:equation:regularized-quantitative-asymptotics}
\operatorname{Ric}_{g_{\epsilon,R}}=\mathcal O(r^{-\tau-2}),\qquad
R_{g_{\epsilon,R}}=\mathcal O(r^{-\tau-2}),\qquad
\nabla_{g_{\epsilon,R}}u_{i,\epsilon,R}-e_i=\mathcal O(r^{-\min(\tau,n-1)+\eta})
\end{equation}
for some $\eta$ satisfying $0<\eta<\min\{\tau+s-(n-2),\ \tfrac{\tau}{2}+s-\tfrac{n-2}{2}\}$, where $s=\min(\tau,n-1)$. Then
\begin{equation}\label{ch15:equation:theta-epsilon-uniform-integrability}
\sup_{\epsilon,R}\int_{M^n}|\Theta_{\epsilon,R}|\,dV_{g_{\epsilon,R}}<\infty.
\end{equation}
\end{lemma}
\begin{proof}
The compact-region integrals are uniformly bounded by the first hypothesis. On the end, put $s=\min(\tau,n-1)$. Substituting \eqref{ch15:equation:regularized-quantitative-asymptotics} into Lemma \ref{ch15:lemma:trace-remainder-expansion} yields
\begin{equation*}
\Theta_{\epsilon,R}=O(r^{-2\tau-2})+O(r^{-\tau-s-2+\eta})+O(r^{-\tau-2s-2+2\eta}).
\end{equation*}
Consequently, the end integral is dominated by a constant times
\begin{equation*}
\int_{R_0}^{\infty}\left(r^{n-3-2\tau}+r^{n-3-\tau-s+\eta}+r^{n-3-\tau-2s+2\eta}\right)dr .
\end{equation*}
All three integrals converge for sufficiently small $\eta>0$, since $2\tau>n-2,\ \tau+s>n-2,\ 2s>n-2$. Combining the compact and exterior estimates proves \eqref{ch15:equation:theta-epsilon-uniform-integrability}.
\end{proof}

\begin{lemma}\label{ch15:lemma:diagonal-subsequence-selection}
Suppose that Lemma \ref{ch15:lemma:diagonal-bochner-error-decomposition} and the iterated singular-layer flux condition of Definition \ref{ch15:defn:singular-layer-flux-condition} hold. Then there exist $\epsilon_j\to0$ and $R_j\to\infty$ such that
\begin{equation*}
\epsilon_jR_j^n\to0,\qquad E_{\epsilon_j,R_j}\to0.
\end{equation*}
\end{lemma}
\begin{proof}
We set
\begin{equation*}
a(\epsilon)=\limsup_{R\to\infty}|E^\Sigma_{\epsilon,R}|,
\end{equation*}
and hence $a(\epsilon)\to0$ by \eqref{ch15:equation:singular-layer-flux-condition}. Fix $\epsilon_j\to0$ with $\epsilon_j\le j^{-4n}$. Then $\epsilon_j^{-1/(2n)}\ge j^2$ for all sufficiently large $j$. By Lemma \ref{ch15:lemma:diagonal-bochner-error-decomposition}, one can choose $R_j\ge j$ such that
\begin{equation*}
R_j\le\epsilon_j^{-1/(2n)},\qquad
|E^\infty_{\epsilon_j,R_j}|+|E^\partial_{\epsilon_j,R_j}|\le j^{-1},
\qquad |E^\Sigma_{\epsilon_j,R_j}|\le a(\epsilon_j)+j^{-1}.
\end{equation*}
The last choice is possible because the definition of limsup makes the stated upper bound valid for every sufficiently large radius, while the two other error bounds also hold eventually. Moreover $\epsilon_jR_j^n\le\epsilon_j^{1/2}\to0$. Summing the three errors proves the lemma.
\end{proof}

\begin{lemma}\label{ch15:lemma:weak-scalar-remainder-control}
Let $\Theta_{\epsilon,R}$ be the regularized trace remainder of Definition \ref{ch15:defn:regularized-trace-remainder}. If $\psi_{\epsilon_j,R_j}^2\Theta_{\epsilon_j,R_j}\to\Theta$ in $L^1(M^n,dV_g)$ and $\int_{M^n}\Theta\,dV_g\ge0$, then
\begin{equation*}
\lim_{j\to\infty}\int\psi_{\epsilon_j,R_j}^2\Theta_{\epsilon_j,R_j}\,dV_{g_{\epsilon_j,R_j}}
=\int_{M^n}\Theta\,dV_g\ge0.
\end{equation*}
\end{lemma}
\begin{proof}
Write $a_j=dV_{g_{\epsilon_j,R_j}}/dV_g$ and $F_j=\psi_{\epsilon_j,R_j}^2\Theta_{\epsilon_j,R_j}$. Uniform equivalence yields $0<c\le a_j\le C$. On $M^n\setminus\Sigma$ one has $\psi_{\epsilon_j,R_j}\to1$ and hence $a_j\to1$; since $\Sigma$ has measure zero, this convergence holds almost everywhere. Since $F_j\to\Theta$ in $L^1(dV_g)$, dominated convergence for the fixed function $\Theta$ yields $\int\Theta a_j\,dV_g\to\int\Theta\,dV_g$, while
\begin{equation*}
\left|\int(F_j-\Theta)a_j\,dV_g\right|\le C\|F_j-\Theta\|_{L^1(dV_g)}\to0.
\end{equation*}
Adding the two limits proves the claim.
\end{proof}

\begin{lemma}\label{ch15:lemma:regularized-ricci-L1-error}
Let $(M^n,g)$ satisfy Definition \ref{ch15:defn:singular-asymptotically-flat-general} with $\tau>n-2$, and let $g_{\epsilon,R}$ be the regularized family of Definition \ref{ch15:defn:regularized-metric}. Then, on the asymptotic end, we may write
\begin{equation*}
\operatorname{Ric}_{g_{\epsilon,R}}=\operatorname{Ric}_g+\mathcal R_{\epsilon,R},
\qquad
\int_{M^n\setminus K}|\mathcal R_{\epsilon,R}|_g\,dV_g\le CR^{-3/2},
\end{equation*}
with $C$ independent of $\epsilon$ and $R$.
\end{lemma}
\begin{proof}
On the asymptotic end, write $h=g-\delta,\ A_R=\varphi_R^2,\ b_R=A_R-1,\ k_{\epsilon,R}=b_Rh$. Put $\beta=R^3$ and $d=d_g$. The definition of $\varphi_R$ yields
\begin{equation}\label{ch15:equation:regularization-coefficient-derivatives}
\begin{aligned}
|b_R|&\le C\beta^{-1},\qquad
|Db_R|\le Cd\,e^{-\beta d^2}+C\beta^{-1}\mathbf1_A,\\
|D^2b_R|&\le C(\beta d^2+1)e^{-\beta d^2}+C\beta^{-1}\mathbf1_A ,
\end{aligned}
\end{equation}
where $D$ denotes coordinate derivatives and $A$ is the fixed plateau annulus. The Ricci difference is schematically composed of $b_RD^2h$, of $Db_R\otimes Dh$ and $(D^2b_R)h$, and of $Dg\otimes Dk_{\epsilon,R}$, coefficient errors times $D^2g$ and $(Dg)^2$, and quadratic terms in $Dk_{\epsilon,R}$.

Since $\tau>n-2$, we obtain
\begin{equation*}
\|b_RD^2h\|_1\le C\beta^{-1}\int^\infty r^{n-\tau-3}\,dr=O(\beta^{-1}).
\end{equation*}
For the mixed first-order term, we use the Gaussian localization directly. Set $t=\sqrt\beta d$ and $r=d+2R_0$ to obtain
\begin{equation*}
\begin{aligned}
\|Db_R\,Dh\|_1
&\le C\beta^{-1}\int_0^\infty t e^{-t^2}
 (2R_0+t/\sqrt\beta)^{n-\tau-2}\,dt+O(\beta^{-1})\\
&=O(\beta^{-1}),
\end{aligned}
\end{equation*}
because $n-\tau-2<0$ and the Gaussian moments are finite. Similarly, we obtain
\begin{equation*}
\begin{aligned}
\|(D^2b_R)h\|_1
&\le C\beta^{-1/2}\int_0^\infty(t^2+1)e^{-t^2}
 (2R_0+t/\sqrt\beta)^{n-\tau-1}\,dt+O(\beta^{-1})\\
&=O(\beta^{-1/2}).
\end{aligned}
\end{equation*}
Indeed, the radial exponent $q:=n-\tau-1$ is strictly less than one; if $q\ge0$, the factor is controlled by $C(1+t^q)$ for $\beta\ge1$, and if $q<0$, it is bounded.

For the quadratic terms, we have
\begin{equation*}
\||Db_R|^2|h|^2\|_1=O(\beta^{-3/2}),\qquad
\||b_R|^2|Dh|^2\|_1=O(\beta^{-2}),
\end{equation*}
where the first estimate follows by the same Gaussian substitution and $n-1-2\tau<3-n\le0$, while the second uses $2\tau>n-2$. Cauchy--Schwarz controls the mixed term. Using $Dk_{\epsilon,R}=Db_R\,h+b_RDh$ and the AF decay also yields
\begin{equation*}
\int|Dg||Db_R||h|\,dV\le C\beta^{-1/2}\int^\infty r^{n-2\tau-2}\,dr=O(\beta^{-1/2}),
\end{equation*}
and
\begin{equation*}
\int|Dg||b_R||Dh|\,dV\le C\beta^{-1}\int^\infty r^{n-2\tau-3}\,dr=O(\beta^{-1}).
\end{equation*}
All remaining coefficient terms have the same or faster decay. Consequently, the regularized Ricci tensor satisfies
\begin{equation}\label{ch15:equation:regularized-ricci-expansion}
\operatorname{Ric}_{g_{\epsilon,R}}=\operatorname{Ric}_g+\mathcal R_{\epsilon,R},
\qquad
\int_{M^n\setminus K}|\mathcal R_{\epsilon,R}|_g\,dV_g\le CR^{-3/2},
\end{equation}
uniformly in $\epsilon$. Taking the trace yields the corresponding scalar-curvature error. The singular transition derivatives are supported in the fixed compact set $\widetilde K$ of Definition \ref{ch15:defn:uniform-harmonic-compactness} (c).
\end{proof}

\begin{theorem}\label{ch15:theorem:adm-mass-well-defined-singular}
Let $(M^n,g)$ satisfy Definition \ref{ch15:defn:singular-asymptotically-flat-general}, and let $g_{\epsilon,R}$ be the regularized metrics of Definition \ref{ch15:defn:regularized-metric}. In the fixed asymptotic chart of that definition, the ADM flux of $(M^n,g)$ converges and
\begin{equation*}
m_{\mathrm{ADM}}(g)=\lim_{R\to\infty}m_{\mathrm{ADM}}(g_{\epsilon,R}),
\end{equation*}
uniformly in $\epsilon$.
\end{theorem}
\begin{proof}
The flux depends only on the smooth end. Its convergence follows from the divergence identity in Lemma \ref{ch15:lemma:adm-chart-invariance}, applied on exterior annuli together with the integrability of $R_g$ and of the quadratic term $Q$ on that end. On the end $\chi_\epsilon\equiv1$. Put $a_R=1-R^{-3}$ and $A_R=\varphi_R^2$, where $a_R$ is a constant and $A_R$ is a function. Writing $g=\delta+h$, we obtain
\begin{equation*}
g_{\epsilon,R}=A_Rg+(1-A_R)\delta=\delta+A_Rh,
\qquad A_R(x)\to a_R^2\quad(r\to\infty).
\end{equation*}
For each fixed $R$, the difference $A_R-a_R^2$ consists of a term supported in a fixed compact annulus and terms having exponential decay on the end; all these terms have zero ADM flux at infinity. Since the ADM integrand is linear and homogeneous of degree one in the first derivatives of the metric, direct evaluation in the fixed asymptotic chart yields the exact identity
\begin{equation*}
m_{\mathrm{ADM}}(g_{\epsilon,R})=a_R^2m_{\mathrm{ADM}}(g)
=(1-R^{-3})^2m_{\mathrm{ADM}}(g).
\end{equation*}
In particular, it follows that
\begin{equation*}
m_{\mathrm{ADM}}(g)-m_{\mathrm{ADM}}(g_{\epsilon,R})
=\bigl[1-(1-R^{-3})^2\bigr]m_{\mathrm{ADM}}(g)\to0,
\end{equation*}
uniformly in $\epsilon$, which proves the stated mass continuity.
\end{proof}
\begin{remark}\label{ch15:remark:singular-chart-scope}
All singular mass statements use the fixed smooth asymptotic chart in Definition \ref{ch15:defn:singular-asymptotically-flat-general}. Admissible changes of asymptotic chart satisfy the standard rigid-motion and lower-order hypotheses. The corresponding mass identification follows from an exterior-annulus calculation or from a low-regularity coordinate-invariance theorem with matching hypotheses \cite{ch15:Bartnik1986,ch15:GrafHafemann2026}.
\end{remark}

\noindent The following result restates Theorem \ref{ch15:theorem:singular-manifold-adm-nonnegativity}.
\begin{theorem}
Let $(M^n,g)$ be an $n\ge3$ asymptotically flat manifold with compact closed hypersurface singularities, and let $g_{\epsilon,R}$ be the regularized metric of Definition \ref{ch15:defn:regularized-metric}.
Assume moreover that $g_{\epsilon,R}$ satisfies the uniform harmonic compactness hypothesis of Definition \ref{ch15:defn:uniform-harmonic-compactness}. Then the following conclusions hold.
\begin{itemize}
\item[(i)] \textup{Mass continuity.} One has
\begin{equation*}
m_{\mathrm{ADM}}(g_{\epsilon,R})
=(1-R^{-3})^2m_{\mathrm{ADM}}(g),
\end{equation*}
uniformly in $\epsilon$; in particular $m_{\mathrm{ADM}}(g_{\epsilon,R})\to m_{\mathrm{ADM}}(g)$ as $R\to\infty$, uniformly in $\epsilon$.
\item[(ii)] \textup{Ricci case.} Assume $\tau>n-2$ and $\operatorname{Ric}_g\ge0$ on $M^n\setminus\Sigma$ and assume the weak curvature regularization
\begin{equation}\label{ch15:equation:ric-reg-nonnegative}
\operatorname{Ric}_{g_{\epsilon,R}}\ge-C\epsilon\,g_{\epsilon,R}
\end{equation}
for a constant $C>0$ independent of $\epsilon,R$. Then $m_{\mathrm{ADM}}(g)\ge0$.
\item[(iii)] \textup{Scalar case.} Assume $R_g\ge0$ on $M^n\setminus\Sigma$ and assume
\begin{equation}\label{ch15:equation:scalar-reg-nonnegative}
R_{g_{\epsilon,R}}\ge-C\epsilon.
\end{equation}
The scalar case requires one of the following three sets of approximation hypotheses:
\begin{enumerate}
\item[(H)] The metric belongs to $C^0\cap W^{1,n}_{\mathrm{loc}}$ across $\Sigma$, is smooth outside a compact set, has nonnegative distributional scalar curvature, and satisfies the non-spin asymptotic and regularity hypotheses of Hafemann \cite{ch15:Hafemann2026}.
\item[(LL)] The manifold $(M^n,g)$ is spin, the metric belongs to $C^0\cap W^{1,n}_{\mathrm{loc}}$ across $\Sigma$, and $g_{\epsilon,R}\to g$ in $W^{1,n}_{\mathrm{loc}}$ \cite{ch15:LeeLeFloch2015}.
\item[(MY)] We have $n=3$ and $M^3=\mathbb R^3$, the metric is continuous across $\Sigma$, and there is a smooth asymptotically flat family $\widehat g_\eta$ converging to $g$ in $C^0_{\mathrm{loc}}$ for which the weak scalar-curvature and approximation hypotheses of Mazurowski--Yao hold \cite{ch15:MazurowskiYao2026}. Their harmonic mass is also assumed to agree with the classical ADM mass determined by the smooth asymptotic end.
\end{enumerate}
Under each alternative, it follows that $m_{\mathrm{ADM}}(g)\ge0$.
\end{itemize}
\end{theorem}
\begin{proof}
\medskip
We first prove mass continuity.

\noindent Mass continuity follows directly from Theorem \ref{ch15:theorem:adm-mass-well-defined-singular}, because the $\epsilon$-deformation is compactly supported and hence invisible at infinity.

\medskip
Next, we consider the Ricci-curvature case.

\noindent The regularized metric $g_{\epsilon,R}$ is a complete smooth asymptotically flat metric on all of $M^n$: one has $g_{\epsilon,R}=\delta$ on $\mathcal H_\epsilon$, hence $g_{\epsilon,R}$ is smooth across $\Sigma$, and, for each fixed $(\epsilon,R)$, the end difference $g_{\epsilon,R}-\delta=\psi_{\epsilon,R}^2(g-\delta)$ obeys the decay \eqref{ch15:equation:unified-exponential-decay}, with constants allowed to depend on those fixed parameters. The uniform end estimates used for the whole family are supplied separately by Definition \ref{ch15:defn:uniform-harmonic-compactness}. Lemma \ref{ch15:lemma:regularized-ricci-L1-error} also yields $R_{g_{\epsilon,R}}\in L^1(M^n)$ for each fixed $(\epsilon,R)$ after taking a trace and using the fixed compact-core estimate. We take $u_{i,\epsilon,R}$ to be the global harmonic functions of $(M^n,g_{\epsilon,R})$ furnished by Lemma \ref{ch15:lemma:harmonic-asymptotic-expansion}, normalized at $p_0$, and set
\begin{equation}\label{ch15:equation:q-regularized-def}
Q_{\epsilon,R}:=\sum_{i=1}^n\left(|\nabla_{g_{\epsilon,R}}^2u_{i,\epsilon,R}|^2+
\operatorname{Ric}_{g_{\epsilon,R}}(\nabla u_{i,\epsilon,R},\nabla u_{i,\epsilon,R})\right).
\end{equation}
The exact mass identity of Proposition \ref{ch15:proposition:master-mass-identity}, applied to the smooth metric $g_{\epsilon,R}$, yields
\begin{equation}\label{ch15:equation:exact-identity-regularized}
\admfactor\,m_{\mathrm{ADM}}(g_{\epsilon,R})=\int_{M^n}Q_{\epsilon,R}\,dV_{g_{\epsilon,R}}.
\end{equation}
Lemma \ref{ch15:lemma:regularized-ricci-L1-error} yields the required uniform end estimate, while the singular transition derivatives are supported in the fixed compact set $\widetilde K$ of Definition \ref{ch15:defn:uniform-harmonic-compactness}(c).
Contracting \eqref{ch15:equation:regularized-ricci-expansion} with the uniformly bounded gradients $\nabla_{g_{\epsilon,R}}u_{i,\epsilon,R}$ of \eqref{ch15:equation:uniform-end-asymptotics-def}, using $\operatorname{Ric}_g\ge0$ on $M^n\setminus\Sigma$ for the first term, the hypothesis \eqref{ch15:equation:ric-reg-nonnegative} on the layer together with the uniform energy bound \eqref{ch15:equation:uniform-core-energy}, and the integrable end estimate in \eqref{ch15:equation:regularized-ricci-expansion}, yields
\begin{equation*}
\begin{aligned}
&\int_{M^n}\sum_{i=1}^n\operatorname{Ric}_{g_{\epsilon,R}}(\nabla u_{i,\epsilon,R},\nabla u_{i,\epsilon,R})\,dV_{g_{\epsilon,R}}\\
&\quad\ge -C\epsilon\int_{\widetilde K}\sum_{i=1}^n|\nabla_{g_{\epsilon,R}}u_{i,\epsilon,R}|^2\,dV_{g_{\epsilon,R}}-CR^{-3/2}\\
&\quad\ge -C'\epsilon-CR^{-3/2}.
\end{aligned}
\end{equation*}
Since the Hessian term in \eqref{ch15:equation:q-regularized-def} is nonnegative, \eqref{ch15:equation:exact-identity-regularized} yields $m_{\mathrm{ADM}}(g_{\epsilon,R})\ge-C''(\epsilon+R^{-3/2})$, and part \textup{(i)} with $\epsilon\to0$ and $R\to\infty$ yields $m_{\mathrm{ADM}}(g)\ge0$.

The truncated Bochner identity takes the form
\begin{equation*}
\admfactor\,m_{\mathrm{ADM}}(g_{\epsilon,R})
=\int_{M^n}\psi_{\epsilon,R}^2Q_{\epsilon,R}\,dV_{g_{\epsilon,R}}+E_{\epsilon,R},
\end{equation*}
where $E_{\epsilon,R}$ denotes the total truncation and boundary-flux error decomposed in Lemma \ref{ch15:lemma:diagonal-bochner-error-decomposition}.

\medskip
Finally, we consider the scalar-curvature case.

\noindent Under the non-spin $C^0\cap W^{1,n}_{\mathrm{loc}}$ hypotheses, Hafemann's distributional positive mass theorem applies directly \cite{ch15:Hafemann2026}.

Under the spin alternative, choose $q$ with $(n-2)/2<q<\tau$. The pointwise decay on the smooth end, together with the $W^{1,n}_{\mathrm{loc}}$ hypothesis on compact sets, yields $g-\delta\in C^0\cap W^{1,n}_{-q}$ in the sense of Lee--LeFloch. Fix a nonnegative $\varphi\in C_c^\infty(M)$ and a diagonal sequence $g_j:=g_{\epsilon_j,R_j}$ with $\epsilon_j\to0$ and $R_j\to\infty$. To pass to the limit in the scalar-curvature distributions, let $h$ be the smooth background metric and, following Lee--LeFloch Definition 2.1, write
\begin{equation*}
J_{\widetilde g}=\frac{d\mu_{\widetilde g}}{d\mu_h},
\qquad
\langle R_{\widetilde g},\varphi\rangle
=-\int V_{\widetilde g}J_{\widetilde g}\cdot\nabla\varphi\,d\mu_h
-\int\varphi V_{\widetilde g}\cdot\nabla J_{\widetilde g}\,d\mu_h
+\int F_{\widetilde g}\varphi J_{\widetilde g}\,d\mu_h .
\end{equation*}
On $\operatorname{supp}\varphi$, the metrics and their inverses are uniformly bounded, their coefficients converge in a bounded almost-everywhere sense, and $g_j\to g$ in $W^{1,n}$. The determinant and its derivatives are locally Lipschitz functions of uniformly positive-definite metric coefficients. Consequently, the following convergences hold:
\begin{equation*}
J_j\to J\quad\text{in }W^{1,n},
\qquad
V_j\to V\quad\text{in }L^n,
\qquad
F_j\to F\quad\text{in }L^{n/2},
\qquad
\nabla J_j\to\nabla J\quad\text{in }L^n,
\end{equation*}
where all limits are taken on the fixed compact support. The three terms in the distributional pairing now converge by the H\"older pairings
\begin{equation*}
L^n\times L^{n/(n-1)},
\qquad
L^n\times L^n\times L^{n/(n-2)},
\qquad
L^{n/2}\times L^{n/(n-2)},
\end{equation*}
after using decompositions such as
\begin{equation*}
V_jJ_j-VJ=(V_j-V)J_j+V(J_j-J),
\end{equation*}
and similarly $V_j\cdot\nabla J_j-V\cdot\nabla J$. Uniform bounds, bounded almost-everywhere convergence, and dominated convergence dispose of the remaining cross terms. Thus $\langle R_{g_j},\varphi\rangle\to\langle R_g,\varphi\rangle$; no local $C^0$ convergence is used. The hypotheses $\varphi\ge0$ and $R_{g_j}\ge-C\epsilon_j$ give
\begin{equation*}
\langle R_{g_j},\varphi\rangle
=\int R_{g_j}\varphi\,dV_{g_j}
\ge-C\epsilon_j\int\varphi\,dV_{g_j}
\longrightarrow0.
\end{equation*}
Therefore $\langle R_g,\varphi\rangle\ge0$ for every nonnegative test function, which is precisely the nonnegativity hypothesis for the limiting distributional scalar curvature. The same estimates may be applied iteratively, first as $R\to\infty$ and then as $\epsilon\to0$.

It remains to identify their generalized mass with the classical mass on the smooth end. Let $F(\rho)$ be the classical spherical ADM flux, and let $m_{LL}$ denote the generalized mass. For every fixed $\eta>0$, continuity on the smooth end and the existence of $\lim_{\rho\to\infty}F(\rho)$ imply
\begin{equation*}
\lim_{\rho\to\infty}\frac1\eta\int_\rho^{\rho+\eta}F(s)\,ds
=\lim_{\rho\to\infty}F(\rho)=2(n-1)\omega_{n-1}m_{\mathrm{ADM}}(g).
\end{equation*}
Lee--LeFloch Definition 2.3 therefore yields $m_{LL}=m_{\mathrm{ADM}}(g)$. Equivalently, their Proposition 2.4 applies because the smooth exterior scalar curvature is integrable and hence determines a finite signed measure outside a compact set \cite[Definition 2.3 and Proposition 2.4]{ch15:LeeLeFloch2015}. Their Theorem 1.1 now yields $m_{\mathrm{ADM}}(g)\ge0$ \cite{ch15:LeeLeFloch2015}.

In dimension three on $\mathbb R^3$, the approximation hypothesis places $g$ within the scope of the continuous-metric theorem of Mazurowski--Yao \cite{ch15:MazurowskiYao2026}, which yields nonnegativity of their harmonic mass. The identification explicitly assumed in the last alternative of part (iii) then yields $m_{\mathrm{ADM}}(g)\ge0$ without a spin assumption.
\end{proof}

\begin{corollary}\label{ch15:theorem:singular-adm-nonnegativity-ricci}
Let $(M^n,g)$ satisfy Definition \ref{ch15:defn:singular-asymptotically-flat-general}. Assume $\tau>n-2$ and $\operatorname{Ric}_g\ge0$ on $M^n\setminus\Sigma$, the weak regularization \eqref{ch15:equation:ric-reg-nonnegative}, and the uniform harmonic compactness hypothesis of Definition \ref{ch15:defn:uniform-harmonic-compactness}. Then $m_{\mathrm{ADM}}(g)\ge0$.
\end{corollary}
\begin{proof}
This is Theorem \ref{ch15:theorem:singular-manifold-adm-nonnegativity}(ii).
\end{proof}
\begin{corollary}\label{ch15:theorem:singular-adm-nonnegativity-scalar}
Let $(M^n,g)$ satisfy Definition \ref{ch15:defn:singular-asymptotically-flat-general}. Assume $R_g\ge0$ on $M^n\setminus\Sigma$, the weak scalar regularization \eqref{ch15:equation:scalar-reg-nonnegative}, the uniform harmonic compactness hypothesis of Definition \ref{ch15:defn:uniform-harmonic-compactness}, and the applicability hypotheses of Theorem \ref{ch15:theorem:singular-manifold-adm-nonnegativity} \textup{(iii)}. Then $m_{\mathrm{ADM}}(g)\ge0$.
\end{corollary}
\begin{proof}
This is Theorem \ref{ch15:theorem:singular-manifold-adm-nonnegativity}(iii).
\end{proof}
\begin{corollary}\label{ch15:theorem:multiple-singularities-nonnegativity}
Let $(M^n,g)$ contain finitely many disjoint compact closed singular hypersurfaces. Assume either $\operatorname{Ric}_g\ge0$ or $R_g\ge0$ on the regular domain, together with the corresponding weak regularization hypothesis \eqref{ch15:equation:ric-reg-nonnegative} or \eqref{ch15:equation:scalar-reg-nonnegative}, the uniform harmonic compactness hypothesis of Definition \ref{ch15:defn:uniform-harmonic-compactness}, and, in the scalar case, the applicability hypotheses of Theorem \ref{ch15:theorem:singular-manifold-adm-nonnegativity} \textup{(iii)}. In the Ricci case assume also $\tau>n-2$. Then $m_{\mathrm{ADM}}(g)\ge0$.
\end{corollary}
\begin{proof}
Apply Theorem \ref{ch15:theorem:singular-manifold-adm-nonnegativity} to the compact singular set $\Sigma=\bigcup_i\mathcal H_i$. Proposition \ref{ch15:proposition:multiple-singularity-global-distance} provides pairwise disjoint transition layers and the multi-layer truncation
\begin{equation}\label{ch15:equation:display-formula-3099}
\Psi_{\epsilon,R}=\varphi_R\prod_i\chi_{\epsilon,i}.
\end{equation}
The boundary flux at infinity is unchanged, hence part (i) applies. Under the Ricci hypotheses, part (ii) yields the conclusion directly. Under the scalar hypotheses, part (iii) applies through the explicitly assumed non-spin distributional, spin distributional, or three-dimensional continuous-metric alternative. The finite union changes neither the assumptions nor the conclusions of these branches.
\end{proof}

\section{Rigidity Theorems for Singular Asymptotically Flat Manifolds}
\label{ch15:section:singular-rigidity}
The rigidity argument has two parts. A diagonal estimate is first derived under the relevant curvature hypotheses, followed by a completion step independent of the curvature choice. The four rigidity theorems below then follow from the same two criteria.
\subsection{Unified Rigidity Criteria}
\label{ch15:subsection:unified-singular-rigidity-criteria}
\subsubsection{Smooth Removability of a Flat \texorpdfstring{$C^2$}{C2} Extension}
Flatness away from a compact set extends across a $C^2$ metric by continuity, after which harmonic coordinates restore smoothness.
\begin{lemma}\label{ch15:lemma:c2-flat-removal}
Let $g$ be a $C^2$ Riemannian metric on a smooth manifold $X^n$, and let $\Sigma\subset X^n$ be a compact subset such that $g$ is smooth and flat on $X^n\setminus\Sigma$. Then $X^n$ admits an atlas in which $g$ is smooth and flat, and $(X^n,g)$ is locally isometric to Euclidean space.
\end{lemma}
\begin{proof}
The Christoffel symbols of a $C^2$ metric are $C^1$, hence its Riemann curvature tensor is continuous. Since the curvature vanishes on $X^n\setminus\Sigma$, it vanishes on all of $X^n$ by continuity.

We next choose a small coordinate ball $U$ and solve the Dirichlet problems
\begin{equation*}
\Delta_g x^k=0\quad\text{in }U,\qquad x^k=y^k\quad\text{on }\partial U,
\end{equation*}
where $y^k$ are the original coordinates. The highest-order coefficients are $C^2$ and the lower-order coefficients are $C^1$; consequently, all coefficients are locally H\"older continuous. Standard Schauder theory yields $x^k\in C^{2,\alpha}(\overline U)$ for some $\alpha\in(0,1)$. After normalizing the metric at the center, the smallness of $g-\delta$ on a sufficiently small ball, the maximum principle, and boundary elliptic estimates show that $D x=(\partial_jx^k)$ is invertible on a slightly smaller ball. Thus $x=(x^1,\dots,x^n)$ supplies harmonic coordinates.

In harmonic coordinates one has the exact identity
\begin{equation}\label{ch15:equation:harmonic-coordinate-ricci}
\operatorname{Ric}_{ij}=-\frac12\Delta_g g_{ij}+Q_{ij}(g,\partial g),
\end{equation}
where $Q_{ij}$ is a polynomial in $(g^{-1},g,\partial g)$ with quadratic dependence on $\partial g$. Since the metric is flat, \eqref{ch15:equation:harmonic-coordinate-ricci} reduces to the elliptic system
\begin{equation}\label{ch15:equation:flat-metric-elliptic-system}
\Delta_g g_{ij}=2Q_{ij}(g,\partial g).
\end{equation}
In the harmonic chart the transformed metric initially belongs to $C^{1,\alpha}$, and \eqref{ch15:equation:flat-metric-elliptic-system} holds in the weak sense. Its highest-order coefficients are $C^{1,\alpha}$ and its right-hand side is $C^\alpha$. Schauder regularity for weak solutions yields $g_{ij}\in C^{2,\alpha}$. At this stage $\partial g\in C^{1,\alpha}$, hence $Q_{ij}\in C^{1,\alpha}$, and another Schauder estimate yields $g_{ij}\in C^{3,\alpha}$. Induction yields $g_{ij}\in C^{m,\alpha}$ for every $m$. Once the metric is smooth, the transition maps between harmonic charts solve elliptic systems with smooth coefficients and are therefore smooth. These charts consequently form a compatible smooth atlas in which $g$ is smooth and flat.
\end{proof}

\begin{lemma}\label{ch15:lemma:flat-af-volume-rigidity}
Let $(X^n,g)$ be a connected complete smooth flat Riemannian manifold. Suppose that the following limit holds at some $p_0\in X$:
\begin{equation*}
\frac{\operatorname{Vol}_g(B(p_0,r))}{r^n}\longrightarrow\omega_n
\qquad(r\to\infty).
\end{equation*}
Then $(X,g)$ is isometric to Euclidean space.
\end{lemma}
\begin{proof}
Since $\operatorname{Ric}_g=0$, Bishop--Gromov comparison applies to the volume ratio $\mathcal V(r):=r^{-n}\operatorname{Vol}_g(B(p_0,r))$. It implies that $\mathcal V(r)$ is nonincreasing \cite{ch11:Schoen1994}. Its limits as $r\to0$ and as $r\to\infty$ both equal $\omega_n$, the latter by hypothesis. Therefore $\mathcal V(r)=\omega_n$ for every $r>0$. Equality in Bishop--Gromov comparison on every ball yields the Euclidean form $dr^2+r^2g_{\mathbb S^{n-1}}$ in normal coordinates about $p_0$, and completeness then yields a global isometry with $\mathbb R^n$.
\end{proof}

\subsubsection{Diagonal Vanishing and Completion}
A zero-mass diagonal limit forces the limiting Hessian energy to vanish; completeness and volume growth then identify the flat filling.
\begin{proposition}\label{ch15:proposition:diagonal-hessian-vanishing}
Let $(M^n,g)$ be asymptotically flat with a compact singular set $\Sigma$, and let $g_{\epsilon,R}$ be a regularized family for which mass continuity, the diagonal error decomposition, and the uniform harmonic compactness hypothesis hold. Assume $m_{\mathrm{ADM}}(g)=0$ and that one of the following two sets of hypotheses holds:
\begin{itemize}
\item[(i)] \textup{Ricci hypotheses.} One has $\tau>n-2$ and $\operatorname{Ric}_g\geq0$ on $M^n\setminus\Sigma$, the weak Ricci regularization \eqref{ch15:equation:ric-reg-nonnegative}, and the singular-layer flux condition appropriate to the chosen truncation.
\item[(ii)] \textup{Scalar hypotheses.} One has $\tau>n-2$ and $R_g\geq0$ on $M^n\setminus\Sigma$, the weak scalar regularization \eqref{ch15:equation:scalar-reg-nonnegative}, the singular-layer flux condition together with $\int_{M^n}\Theta\,dV_g\geq0$, and the $L^1$ convergence of the weighted regularized trace remainders along the diagonal sequence of Lemma \ref{ch15:lemma:diagonal-subsequence-selection}.
\end{itemize}
Then there are $\epsilon_j\to0$ and $R_j\to\infty$ such that
\begin{equation}\label{ch15:equation:diagonal-hessian-vanishing}
\lim_{j\to\infty}\int_{M^n}\psi_{\epsilon_j,R_j}^2\sum_i|\nabla_{g_{\epsilon_j,R_j}}^2u_{i,\epsilon_j,R_j}|^2\,dV_{g_{\epsilon_j,R_j}}=0.
\end{equation}
\end{proposition}
\begin{proof}
\medskip
We first verify the Ricci-curvature hypotheses.

\noindent The truncated Bochner identity yields
\begin{equation}\label{ch15:equation:hessian-weak-estimate}
\begin{aligned}
\int_{M^n}\psi_{\epsilon,R}^2\sum_i|\nabla_{g_{\epsilon,R}}^2u_{i,\epsilon,R}|^2\,dV_{g_{\epsilon,R}}
\le{}&\admfactor\,m_{\mathrm{ADM}}(g_{\epsilon,R})-E_{\epsilon,R}\\
&-\int_{M^n}\psi_{\epsilon,R}^2\sum_i\operatorname{Ric}_{g_{\epsilon,R}}(\nabla u_{i,\epsilon,R},\nabla u_{i,\epsilon,R})\,dV_{g_{\epsilon,R}} .
\end{aligned}
\end{equation}
The transition derivatives are supported in the fixed compact set $\widetilde K$, while the integrable end estimate \eqref{ch15:equation:regularized-ricci-expansion} and $\operatorname{Ric}_g\ge0$ give
\begin{equation*}
-\int_{M^n}\psi_{\epsilon,R}^2\sum_i\operatorname{Ric}_{g_{\epsilon,R}}(\nabla u_{i,\epsilon,R},\nabla u_{i,\epsilon,R})\,dV_{g_{\epsilon,R}}
\le C\epsilon\int_{\widetilde K}\sum_i|\nabla u_{i,\epsilon,R}|^2\,dV_{g_{\epsilon,R}}+CR^{-3/2}.
\end{equation*}
The uniform core energy \eqref{ch15:equation:uniform-core-energy} bounds the compact integral by a constant. Lemma \ref{ch15:lemma:diagonal-subsequence-selection} supplies $\epsilon_j\to0$ and $R_j\to\infty$ such that $\epsilon_jR_j^n\to0$ and $E_{\epsilon_j,R_j}\to0$. Since $m_{\mathrm{ADM}}(g)=0$, mass continuity makes the boundary term tend to zero. Consequently, the left-hand side of \eqref{ch15:equation:hessian-weak-estimate} tends to zero along this diagonal sequence.

\medskip
We then verify the scalar-curvature hypotheses.

\noindent The scalar Bochner identity yields
\begin{equation}\label{ch15:equation:scalar-hessian-localized}
\begin{aligned}
\int_{M^n}\psi_{\epsilon,R}^2\sum_i|\nabla^2u_{i,\epsilon,R}|^2\,dV_{g_{\epsilon,R}}
\le{}&\admfactor\,m_{\mathrm{ADM}}(g_{\epsilon,R})-E_{\epsilon,R}\\
&-\int_{M^n}\psi_{\epsilon,R}^2R_{g_{\epsilon,R}}\,dV_{g_{\epsilon,R}}
-\int_{M^n}\psi_{\epsilon,R}^2\Theta_{\epsilon,R}\,dV_{g_{\epsilon,R}} .
\end{aligned}
\end{equation}
On the fixed inner plateau away from the singular collar one has $g_{\epsilon,R}=g$ and hence $R_{g_{\epsilon,R}}=R_g\ge0$. The remaining part of the fixed compact core, including the transition region and the neighborhood on which $\chi_\epsilon=0$, is contained in $\widetilde K$ and is controlled by \eqref{ch15:equation:scalar-reg-nonnegative}; on the end, taking the trace of \eqref{ch15:equation:regularized-ricci-expansion} and using $\tau>n-2$ give
\begin{equation*}
-\int_{M^n}\psi_{\epsilon,R}^2R_{g_{\epsilon,R}}\,dV_{g_{\epsilon,R}}
\le C\epsilon\int_{\widetilde K}\psi_{\epsilon,R}^2\,dV_{g_{\epsilon,R}}+CR^{-3/2}
\le C\epsilon+CR^{-3/2}.
\end{equation*}
Along the diagonal sequence in the hypotheses, mass continuity, Lemma \ref{ch15:lemma:diagonal-subsequence-selection}, and Lemma \ref{ch15:lemma:weak-scalar-remainder-control} therefore give
\begin{equation*}
\lim_{j\to\infty}\int_{M^n}\psi_{\epsilon_j,R_j}^2\sum_i|\nabla^2u_{i,\epsilon_j,R_j}|^2\,dV_{g_{\epsilon_j,R_j}}=0.
\end{equation*}
\end{proof}

\begin{proposition}\label{ch15:proposition:singular-rigidity-completion}
Let $(M^n,g)$ be asymptotically flat with a compact singular set $\Sigma$, with $M^n\setminus\Sigma$ connected. Suppose also that $m_{\mathrm{ADM}}(g)=0$, that $g$ admits a $C^2$ extension across $\Sigma$, and that the regularized metrics satisfy the uniform harmonic compactness hypothesis. If \eqref{ch15:equation:diagonal-hessian-vanishing} holds along a diagonal sequence, then $g$ admits a smooth flat extension across $\Sigma$ and $(M^n,g)$ is isometric to $\mathbb R^n$.
\end{proposition}
\begin{proof}
Using Lemma \ref{ch15:lemma:local-compactness-regularized-harmonic}, we pass to a subsequence converging in $C^{1,\alpha}_{\mathrm{loc}}(M^n\setminus\Sigma)$ and weakly in $W^{2,2}_{\mathrm{loc}}(M^n\setminus\Sigma)$ to harmonic functions $u_i$. Since $\psi_{\epsilon_j,R_j}\to1$ and $g_{\epsilon_j,R_j}\to g$ in $C^1$ on every compact subset of $M^n\setminus\Sigma$, the weights and volume elements in the following integrals converge uniformly, while the local $W^{2,2}$ bounds are uniform. Weak lower semicontinuity of the $L^2$ norm therefore yields
\begin{equation*}
\int_{A}\sum_i|\nabla_g^2u_i|^2\,dV_g
\le\liminf_{j\to\infty}\int_A\psi_{\epsilon_j,R_j}^2\sum_i|\nabla_{g_{\epsilon_j,R_j}}^2u_{i,\epsilon_j,R_j}|^2\,dV_{g_{\epsilon_j,R_j}}=0
\end{equation*}
for every compact $A\subset M^n\setminus\Sigma$. Hence $\nabla_g^2u_i\equiv0$ on $M^n\setminus\Sigma$. The gradients are parallel and, by the asymptotic normalization of the harmonic construction, their Gram matrix is $\delta_{ij}$ on the connected regular domain. Thus the regular domain is flat.

The $C^2$ extension has continuous Riemann curvature; since the curvature vanishes on $M^n\setminus\Sigma$, it vanishes across $\Sigma$. Lemma \ref{ch15:lemma:c2-flat-removal} upgrades the flat $C^2$ extension to a smooth flat metric. This regularization changes neither the metric nor its completeness or volume form. The original AF chart has Euclidean volume growth because its volume element is $1+O(r^{-\tau})$. Lemma \ref{ch15:lemma:flat-af-volume-rigidity} therefore identifies the completed manifold with $\mathbb R^n$.
\end{proof}

\subsection{Rigidity under Ricci Nonnegativity}
\label{ch15:subsection:rigidity-ricci-singular}
Under nonnegative Ricci curvature, the general diagonal criterion applies without any additional trace-remainder hypothesis.

\begin{theorem}\label{ch15:theorem:singular-rigidity-ricci} 
Let $(M^n,g)$ satisfy Definition \ref{ch15:defn:singular-asymptotically-flat-general}, assume $M^n\setminus\Sigma$ is connected, and assume
\begin{itemize}
\item[(a)] $\tau>n-2$ and $\operatorname{Ric}_g\ge0$ on $M^n\setminus\Sigma$;
\item[(b)] the weak regularization \eqref{ch15:equation:ric-reg-nonnegative} holds;
\item[(c)] the singular-layer flux condition of Definition \ref{ch15:defn:singular-layer-flux-condition} holds;
\item[(d)] $m_{\mathrm{ADM}}(g)=0$;
\item[(e)] $g$ admits a $C^2$ extension across $\Sigma$;
\item[(f)] the uniform harmonic compactness hypothesis of Definition \ref{ch15:defn:uniform-harmonic-compactness} holds.
\end{itemize}
Then $g$ admits a smooth flat extension across $\Sigma$, and $(M^n,g)$ is isometric to $\mathbb R^n$.
\end{theorem}
\begin{proof}
Proposition \ref{ch15:proposition:diagonal-hessian-vanishing}(i) supplies a diagonal sequence satisfying \eqref{ch15:equation:diagonal-hessian-vanishing}. Proposition \ref{ch15:proposition:singular-rigidity-completion} therefore yields the smooth flat extension and the isometry with $\mathbb R^n$.
\end{proof}

\subsection{Rigidity under Nonnegative Scalar Curvature}
\label{ch15:subsection:rigidity-scalar-singular}

For scalar rigidity, the trace remainder is controlled together with the curvature error. We impose an integral sign condition on the limit remainder and $L^1$ convergence of the weighted regularized remainders along the diagonal sequence.

\begin{theorem}\label{ch15:theorem:singular-rigidity-scalar}
Let $(M^n,g)$ satisfy Definition \ref{ch15:defn:singular-asymptotically-flat-general}. Suppose that the regular domain is connected and that $\tau>n-2$ and $R_g\ge0$ hold on $M\setminus\Sigma$. Assume the weak scalar regularization \eqref{ch15:equation:scalar-reg-nonnegative}, the singular-layer flux condition of Definition \ref{ch15:defn:singular-layer-flux-condition}, and the uniform harmonic compactness hypothesis of Definition \ref{ch15:defn:uniform-harmonic-compactness}. We further impose zero ADM mass and a $C^2$ extension across $\Sigma$, together with
\begin{equation*}
\int_{M^n}\Theta\,dV_g\ge0,
\end{equation*}
where $\Theta=\Theta_\infty$ is the limit trace remainder on the regular domain from Definition \ref{ch15:defn:limit-trace-remainder}. Let $\Theta_{\epsilon,R}$ be the regularized trace remainder of Definition \ref{ch15:defn:regularized-trace-remainder}. Finally, we assume that $\psi_{\epsilon_j,R_j}^2\Theta_{\epsilon_j,R_j}\to\Theta$ in $L^1(M^n,dV_g)$ along a diagonal sequence furnished by Lemma \ref{ch15:lemma:diagonal-subsequence-selection}. Then $g$ admits a smooth flat extension across $\Sigma$, and $(M^n,g)$ is isometric to $\mathbb R^n$.
\end{theorem}

\begin{proof}
Proposition \ref{ch15:proposition:diagonal-hessian-vanishing}(ii) supplies a diagonal sequence satisfying \eqref{ch15:equation:diagonal-hessian-vanishing}. Proposition \ref{ch15:proposition:singular-rigidity-completion} therefore yields the smooth flat extension and the isometry with $\mathbb R^n$.
\end{proof}

\subsection{Isolated Point Singularities}
\label{ch15:subsection:isolated-singularity-rigidity}
Replacing a hypersurface layer by a punctured ball changes the volume and flux scales but leaves the rigidity mechanism intact.
\begin{definition}\label{ch15:defn:point-regularization-and-growth}
An isolated point singularity $p$ with finite-distance completion requires $M$ to be connected and requires $g\in C^0(M)\cap C^\infty(M\setminus\{p\})$ to be positive definite on $M$ and to induce a complete length metric. In particular, the distance $d_{g,p}:=\operatorname{dist}_g(\cdot,p)$ is finite on $M$. We fix a smooth background metric $\delta$ equal to the Euclidean metric on the asymptotic end. There are a compact set $K$ containing $p$ and a diffeomorphism from $M\setminus K$ onto a Euclidean exterior region, on which the metric satisfies the decay in Definition \ref{ch15:defn:asymptotically-flat-manifold}; moreover $R_g\in L^1(M\setminus\{p\})$. The distance $d_{g,p}$ is distinct from the smooth radial function $d_g$ used in the outer exponential cutoff. Euclidean-type volume growth means
\begin{equation}\label{ch15:equation:point-volume-growth}
\operatorname{Vol}_g(B_r(p)\setminus\{p\})=O(r^n)\qquad(r\to0).
\end{equation}
The associated point regularization is
\begin{equation}\label{ch15:equation:point-regularization}
\chi_\epsilon^p=\theta\Bigl(\frac{d_{g,p}-\epsilon}{\epsilon}\Bigr),\qquad
\psi_{\epsilon,R}^p=\varphi_R\chi_\epsilon^p,\qquad
g_{\epsilon,R}=(\psi_{\epsilon,R}^p)^2g+(1-(\psi_{\epsilon,R}^p)^2)\delta.
\end{equation}
\end{definition}

\subsubsection{Point-Cutoff Layer Estimates}
Euclidean-type volume growth makes the point-cutoff estimates one power of $\epsilon$ better than their hypersurface counterparts.
\begin{lemma}\label{ch15:lemma:point-layer-estimates}
Let $p$ be an isolated point singularity with finite metric completion, a $C^2$ extension across $p$, and Euclidean-type volume growth \eqref{ch15:equation:point-volume-growth}. For the cutoff $\chi_\epsilon^p$ in \eqref{ch15:equation:point-regularization}, one has
\begin{equation}\label{ch15:equation:point-gradient-energy}
\int_{B_{2\epsilon}(p)}|\nabla_g\chi_\epsilon^p|^2\,dV_g
=\mathcal{O}(\epsilon^{n-2}).
\end{equation}
For every smooth function $f$ with $|\nabla_g f|\leq L$ on $B_{2\epsilon}(p)$, we also have
\begin{equation}\label{ch15:equation:point-flux-estimate}
\int_{B_{2\epsilon}(p)}|\nabla_g\chi_\epsilon^p|\,|\nabla_g f|\,dV_g
=\mathcal{O}(\epsilon^{n-1}L).
\end{equation}
\end{lemma}
\begin{proof}
The function $\chi_\epsilon^p$ has the form $\theta((d_{g,p}-\epsilon)/\epsilon)$, with $\theta'$ bounded and supported in $(0,1)$. Hence
\begin{equation}\label{ch15:equation:point-gradient-bound}
|\nabla_g\chi_\epsilon^p|
\leq \frac{\|\theta'\|_{L^\infty}}{\epsilon}|\nabla_gd_{g,p}|
\leq\frac{C}{\epsilon},
\end{equation}
because the $C^2$ extension supplies a normal coordinate ball at $p$, while the original metric is smooth on its punctured part. For all sufficiently small $\epsilon$, the punctured transition layer lies inside this ball and away from the cut locus. Hence $d_{g,p}$ is smooth on the transition layer and $|\nabla_gd_{g,p}|=1$ there; the cutoff vanishes on a neighborhood of $p$, where no differentiability of the distance is needed. The support of $\nabla_g\chi_\epsilon^p$ is contained in the punctured layer $B_{2\epsilon}(p)\setminus B_\epsilon(p)$, whose volume is $\mathcal{O}(\epsilon^n)$ by \eqref{ch15:equation:point-volume-growth}.

Squaring \eqref{ch15:equation:point-gradient-bound} and integrating over this layer yields
\begin{equation*}
\int_{B_{2\epsilon}(p)}|\nabla_g\chi_\epsilon^p|^2\,dV_g
\leq\frac{C^2}{\epsilon^2}\operatorname{Vol}_g(B_{2\epsilon}(p)\setminus\{p\})
=\mathcal{O}(\epsilon^{n-2}),
\end{equation*}
which is \eqref{ch15:equation:point-gradient-energy}. For the weighted flux term, Cauchy--Schwarz yields
\begin{equation*}
\begin{aligned}
\int_{B_{2\epsilon}(p)}|\nabla_g\chi_\epsilon^p|\,|\nabla_g f|\,dV_g
&\leq L\int_{B_{2\epsilon}(p)}|\nabla_g\chi_\epsilon^p|\,dV_g\\
&\leq L\,\operatorname{Vol}_g(B_{2\epsilon}(p))^{1/2}
\left(\int_{B_{2\epsilon}(p)}|\nabla_g\chi_\epsilon^p|^2\,dV_g\right)^{1/2}\\
&=\mathcal{O}(L\,\epsilon^{n/2}\epsilon^{(n-2)/2})
=\mathcal{O}(\epsilon^{n-1}L),
\end{aligned}
\end{equation*}
which proves \eqref{ch15:equation:point-flux-estimate}.
\end{proof}

\noindent The following result restates Theorem \ref{ch15:theorem:isolated-singularity-rigidity}.
\begin{theorem}
Let $(M^n,g)$ with $n\ge3$ be asymptotically flat with an isolated point singularity $p$ and finite-distance completion at $p$. Assume the volume growth and point regularization of Definition \ref{ch15:defn:point-regularization-and-growth}. Assume the curvature, weak regularization, uniform compactness, zero-mass, and $C^2$-extension hypotheses of either Theorem \ref{ch15:theorem:singular-rigidity-ricci} or Theorem \ref{ch15:theorem:singular-rigidity-scalar}, with $\Sigma=\{p\}$ and with the singular-layer flux condition replaced by the point-layer condition below.
The point-layer flux condition is obtained from \eqref{ch15:equation:singular-layer-flux-condition} by replacing $\chi_\epsilon$ and $\psi_{\epsilon,R}$ by $\chi_\epsilon^p$ and $\psi_{\epsilon,R}^p$, respectively, and replacing the integration domain $\mathcal H_{2\epsilon}$ by $B_{2\epsilon}(p)\setminus\{p\}$. Then the filled metric is smooth and flat across $p$, and $(M^n,g)$ is isometric to $\mathbb R^n$.
\end{theorem}
\begin{proof}
Lemma \ref{ch15:lemma:point-layer-estimates} replaces the hypersurface-layer estimates in the diagonal error decomposition. The cutoff energy vanishes for $n\geq3$. The weighted point-layer flux is controlled by the explicitly assumed point-layer condition; Lemma \ref{ch15:lemma:point-layer-estimates} also yields its quantitative bound whenever a uniform gradient bound is available. The outer-layer calculation alone yields mass continuity; the point-layer estimates control only the diagonal errors. Thus Proposition \ref{ch15:proposition:diagonal-hessian-vanishing} applies with $\Sigma=\{p\}$ under either the Ricci or the scalar alternative. Since $n\geq3$, the regular domain $M^n\setminus\{p\}$ is connected, and Proposition \ref{ch15:proposition:singular-rigidity-completion} yields the smooth flat filling and the isometry with $\mathbb R^n$.
\end{proof}

\subsection{Multiple Singularities}
\label{ch15:subsection:multiple-singularities-rigidity}
Finite multiplicity adds only a finite sum of disjoint layer errors once the regular domain remains connected.

\noindent The following result restates Theorem \ref{ch15:theorem:multiple-singularities-rigidity}.
\begin{theorem}
Let $(M^n,g)$ contain finitely many disjoint compact closed singular hypersurfaces, with connected regular domain. Assume the hypotheses of either Theorem \ref{ch15:theorem:singular-rigidity-ricci} or Theorem \ref{ch15:theorem:singular-rigidity-scalar}, with the multi-layer truncation \eqref{ch15:equation:display-formula-3099} and the singular-layer flux condition summed over the disjoint layers. If $m_{\mathrm{ADM}}(g)=0$ and $g$ admits a $C^2$ extension across every component, then $g$ admits a smooth flat extension across every component, and $(M^n,g)$ is isometric to $\mathbb R^n$.
\end{theorem}
\begin{proof}
We apply Proposition \ref{ch15:proposition:diagonal-hessian-vanishing} with $\Sigma=\bigcup_i\mathcal H_i$ and the multi-layer truncation \eqref{ch15:equation:display-formula-3099}. The pairwise disjoint layers furnished by Proposition \ref{ch15:proposition:multiple-singularity-global-distance} make their errors a finite sum, which is controlled by the summed singular-layer flux condition. Since the remaining hypotheses are exactly those of the Ricci or scalar alternative, Proposition \ref{ch15:proposition:singular-rigidity-completion} yields the smooth flat extension across every component and the isometry with $\mathbb R^n$. All uniform constants may be chosen as finite maxima over the finitely many components, and connectedness of the regular domain makes the limiting Gram matrix constant across all components of the singular set.
\end{proof}


\chapter[Geometric Mass Inequalities via Exponential Cutoff II]{Geometric Mass Inequalities via Exponential Cutoff II: Arbitrary-Dimensional Mass--Area Inequalities and Singular Metrics}
\label{chap:penrose}
\setcounter{hypothesis}{0}
 \begin{paperabstract}
In this paper, we establish an arbitrary-dimensional closure principle for the Riemannian Penrose inequality on asymptotically flat metrics with compact closed hypersurface singularities and compact Caccioppoli target boundaries. Admissible smoothing families are specified by geometric admissibility of the regularized exteriors together with convergence of their masses and horizon areas. A complementary closure theorem bounds the mass from below by the limiting regularized capacity. At the asymptotic end, separated double-layer exponential regularizations establish the exact fixed-chart flux law $\mathfrak m_{\Phi}(g_{\vec\epsilon,R;\alpha})=(1-R^{-\alpha})^2\mathfrak m_{\Phi}(g)$ for every $\alpha>0$ and every finite family of singular layers. The fixed-chart ADM masses therefore converge to $m_{\mathrm{ADM}}(g)$. Under uniform harmonic compactness, the complete modified harmonic frame converges on the regular domain, linking the singular Penrose limit with the analytic theory of the first paper in this series. We also introduce an intrinsic log-radial conformal class in every dimension. For these metrics, distributional superharmonicity of the conformal factor encodes nonnegative scalar curvature, including the surface measure carried by mean-curvature jumps. Explicit mollifiers produce smooth exteriors with outermost minimizing minimal spheres, convergent ADM masses, and convergent horizon areas. Monotonicity of an energy associated with the rescaled conformal factor proves the sharp inequality directly on the singular metric; equality characterizes the Schwarzschild exterior. The three-dimensional Hawking-mass and weak-flow calculations provide a further specialization with an explicit integrated signed-curvature defect.
\end{paperabstract}
\vspace{0.4em}
\noindent{\small \textbf{Keywords:} Riemannian Penrose inequality; ADM mass; mass--capacity inequality; outermost minimal surface; singular metrics; log-radial conformal metrics\par}
\noindent{\small \textbf{2020 Mathematics Subject Classification:} Primary 53C21; Secondary 53C24, 83C40, 83C57\par}
\vspace{0.8em}

\section{Introduction}
\label{ch16:section:introduction}
The main theorems are motivated by the interplay between asymptotic mass fluxes, interior horizon geometry, and singular approximation.
\subsection{Background}
\label{ch16:subsection:background}
The Riemannian Penrose inequality relates the total mass of an isolated gravitational system to the area of its outermost horizon. In geometric units and in spatial dimension three, its sharp form is
\begin{equation}
\label{ch16:equation:penrose-main-display}
m_{\mathrm{ADM}}(g)\geq \sqrt{\frac{|\Sigma|_g}{16\pi}}.
\end{equation}
Here $\Sigma$ is an outermost compact minimal surface, and $|\Sigma|_g$ denotes its two-dimensional area. The constant is fixed by the Schwarzschild time slice, whose horizon radius and area are $2m$ and $16\pi m^2$, respectively. Penrose's original argument combined gravitational collapse, horizon-area growth, and mass loss by radiation \cite{ch16:Penrose1973}; the mathematical formulation and its relation to cosmic censorship are surveyed in \cite{ch16:BrayChrusciel2004}. On a time-symmetric initial data set, the dominant energy condition reduces to $R_g\geq0$, while the apparent-horizon equation $H+\operatorname{tr}_{\Sigma}K=0$ reduces to $H=0$.

Mars' survey describes the Riemannian, charged, and spacetime formulations and the role of cosmic censorship in the Penrose program \cite{ch16:Mars2009}. This broader context motivates separating the time-symmetric mass--area inequality from the more general spacetime problem.

Two geometric-flow methods establish complementary forms of \eqref{ch16:equation:penrose-main-display}. Huisken--Ilmanen developed weak inverse mean curvature flow and proved the inequality for each connected component of an outermost minimal surface \cite{ch05:HuiskenIlmanen2001}. Bray introduced a conformal flow of metrics and proved the total-area inequality for an arbitrary finite collection of horizon components \cite[Theorem 1]{ch05:Bray2001}. Thus inverse mean curvature flow controls a component, whereas the conformal flow controls their total area. For a connected component, Benatti--Fogagnolo--Mazzieri subsequently reached the optimal $C^1_\tau$-decay range $\tau>1/2$ and also identified the ADM and isoperimetric masses under those hypotheses \cite[Theorems 1.1 and 1.4]{ch16:BFM2025}.

The equality and stability theories provide further structure around the Schwarzschild model. Huang--Wu characterized equality for asymptotically flat graphs in every dimension \cite{ch16:HuangWu2015}, while Lee--Sormani studied near-equality for rotationally symmetric metrics \cite{ch16:LeeSormani2012}. Allen established stability conclusions for regions foliated by controlled inverse mean curvature flow under $L^2$ metric convergence \cite{ch16:Allen2018}. Dong subsequently proved stability of the three-dimensional Riemannian Penrose inequality in a pointed measured Gromov--Hausdorff setting modulo negligible domains and boundary-area perturbations \cite{ch16:Dong2025}. Dong--Song also established stability of Euclidean $3$-space for the positive mass theorem \cite{ch16:DS25}. In a complementary convergence framework, Jauregui--Lee proved lower semicontinuity of mass in dimension three under pointed $C^0$ Cheeger--Gromov convergence using Huisken's isoperimetric mass \cite{ch16:JaureguiLee2019}.

Capacity and mass--capacity inequalities form another link between horizon geometry and global mass. Sharp capacity--mass relations enter Bray's conformal flow, and Bray--Miao gave a weak inverse-mean-curvature-flow proof for connected three-dimensional boundaries \cite[Corollary 1]{ch16:BrayMiao2008}. Freire--Schwartz established mass--capacity and volumetric Penrose inequalities, with equality analysis, for smooth conformally flat manifolds in arbitrary dimension \cite[Theorem 1]{ch16:FreireSchwartz2014}. Mazurowski--Yao proved a sharp mass--conformal-capacity inequality and a volumetric Penrose inequality with stability for three-dimensional conformally flat exteriors of balls, using level sets of a $3$-harmonic potential \cite[Theorems 24 and 26 and Corollary 25]{ch16:MazurowskiYao2025Conformal}. Their logarithmic conformal capacity is distinct from the normalized $2$-capacity in \hyperref[ch16:hyp:capacity-convergence]{H4}. Mantoulidis--Miao--Tam derived capacity bounds related to quasi-local mass and developed singular fill-ins in their analysis of mean-convex extensions \cite{ch16:MantoulidisMiaoTam2020}. These variational characterizations complement the conformal-flow mechanism used below.

The dimensional extension is based primarily on the conformal-flow branch. Bray--Lee treated dimensions less than eight \cite[Theorem 1.3]{ch05:BrayLee2009}, and Bi--Zhu established the inequality in every dimension for almost-minimizing Caccioppoli boundaries with their stated outermost-enclosure and extension hypotheses \cite[Theorem 1.2]{ch16:BiZhu2026}. Graphical geometries admit a different, more explicit mechanism: Lam expressed the mass through a divergence identity and used the Aleksandrov--Fenchel inequality for convex boundary components, again in arbitrary dimension \cite[Theorem 6 and Corollary 7]{ch05:Lam2011}.

The higher-dimensional argument also relies on positive mass and minimal-hypersurface regularity. Schoen--Yau's original proof is the three-dimensional starting point \cite{ch15:Schoen1979}; Lohkamp's compactness approach and Schoen--Yau's analysis of minimal-hypersurface singularities address different higher-dimensional difficulties \cite{ch15:Lohkamp2006,ch10:SchoenYau2019}. Quantitative stratification supplies further control of singular sets \cite{ch12:CheegerNaberHarmonic2013}. Generic regularity in dimensions $9$ and $10$, improved generic regularity for codimension-one minimizing integral currents, and generic regularity in dimension $11$ were developed by Chodosh--Mantoulidis--Schulze and Chodosh--Mantoulidis--Schulze--Wang \cite{ch07:ChodoshMantoulidisSchulze2023,ch15:CMS24,ch15:Chodosh2025}. Bi--Hao--He--Shi--Zhu proved the Riemannian positive mass theorem through dimension $19$ \cite{ch16:Bi2026}, and Brendle--Wang developed a dimension-descent scheme for arbitrary dimension \cite{ch15:Brendle2026}.

Related spacetime and arbitrary-end theories clarify which mass inputs are available. Eichmair--Huang--Lee--Schoen proved the spacetime positive mass theorem in dimensions less than eight \cite{ch16:Eichmair2016}. Brendle--Wang studied spacetime positive energy in arbitrary dimension, while Hirsch--Khuri--Lesourd--Zhang developed hyperboloidal and spacetime positive mass theorems in all dimensions \cite{ch16:BrendleWang2026,ch16:HKLZ2026}. Tsang treated initial data sets with arbitrary ends \cite{ch16:Tsang2026}. Lesourd--Unger--Yau proved the positive mass theorem with arbitrary ends in dimensions at most seven, and Cecchini--Lesourd--Zeidler established spin positive mass theorems with arbitrary ends and dominant energy shields \cite{ch16:Lesourd2024,ch15:CecchiniLesourdZeidler2024}. Eichmair--Koerber's work on Schoen's conjecture concerns limits of isoperimetric surfaces \cite{ch15:Eichmair2023}.

Graphical, boundary, corner, and charged geometries require additional structures. Koerber proved the Riemannian Penrose inequality for three-dimensional asymptotically flat manifolds with noncompact boundary and an asymptotic region modelled on a half-space, using a weak free-boundary inverse mean curvature flow and a modified Hawking mass \cite{ch16:Koerber2023}. Lu--Miao established rigidity for the Riemannian Penrose inequality with corners \cite{ch16:LuMiao2021}. Khuri--Weinstein--Yamada proved the charged Riemannian Penrose inequality for multiple black holes using a conformal-flow adaptation \cite{ch16:KhuriWeinsteinYamada2017}. The closure theorem below addresses arbitrary-dimensional time-symmetric exteriors through fixed-end mass--area approximation.

Low-regularity positive mass theory supplies several distinct singular frameworks. Lee--LeFloch treated distributional scalar curvature in the spin setting \cite{ch15:LeeLeFloch2015}. Hafemann developed a non-spin low-regularity theorem, and Graf--Hafemann used coordinate isoperimetric mass and a density theorem for distributional scalar curvature \cite{ch15:Hafemann2026,ch15:GrafHafemann2026}. Mazurowski--Yao studied continuous metrics in dimension three, while Burkhardt-Guim treated continuous perturbations of Euclidean space through Ricci-flow weak curvature \cite{ch15:MazurowskiYao2026,ch16:BurkhardtGuim2026}. For smooth one-ended three-manifolds with nonnegative scalar curvature, a compact (possibly empty) minimal boundary, and no other compact minimal surface, Benatti--Fogagnolo identified the Mazurowski--Yao mass with Huisken's isoperimetric mass under the decay $|g-\delta|=O(r^{-\tau})$ with $\tau>1/2$; they also derived a connected-component Penrose inequality in the asymptotically Schwarzschildian setting \cite[Theorem 1.1 and Corollary 3.10]{ch16:BenattiFogagnolo2026}. Lee--Litzinger--Simon addressed optimal regularity and positive mass for distributional scalar-curvature lower bounds \cite{ch15:LeeLitzingerSimon2026}. LeFloch established a positive mass theorem under integral decay and weak regularity, and Lundgren--Meco introduced a weak ADM mass with finiteness and coordinate-invariance results \cite{ch15:LeFloch2026Weak,ch16:LundgrenMeco2026}. He--Shi--Yu proved singularity-removal rigidity for minimal hypersurfaces \cite{ch15:HSY26}. Khuri--Wang--Wang treated all-dimensional positive mass for low-codimension singular sets \cite{ch16:KWW2026}. The approximation developed below retains a fixed smooth asymptotic chart and localizes the singular perturbation to codimension-one transition layers.

Other developments change either the analytic tool or the geometric boundary condition. Herzlich used the Dirac operator with spectral boundary conditions \cite{ch16:Herzlich1997}, while Agostiniani--Mantegazza--Mazzieri--Oronzio gave a nonlinear-potential proof for a connected horizon \cite[Theorem 2.2]{ch05:AgostinianiPenrose2022}. Miao localized the inequality on compact bodies surrounding horizons \cite[Theorem 1]{ch16:Miao2009}. McCormick--Miao obtained Penrose-like inequalities for suitable nonminimal boundaries in dimensions $3\leq n\leq7$ \cite[Theorems 1.2 and 1.3]{ch16:McCormickMiao2019}, and Zhu replaced a prescribed horizon by an area infimum in a three-dimensional punctured Euclidean background \cite[Theorem 1.4]{ch16:Zhu2024}. The analysis below develops harmonic mass fluxes, explicit truncation errors, and singular approximation.

Layered concentration for critical Hardy--Sobolev equations, rectifiable-set analysis for stable varifolds, and the exponential-truncation theory of ADM mass form the immediate background for this second paper \cite{zeng:ch04,zeng:ch09,zeng:ch15}. The last of these constructs harmonic functions asymptotic to Cartesian coordinates, sums the Bochner identity, identifies the ADM flux with a global Hessian--curvature integral, and separates the asymptotic end from compact singular hypersurfaces. The conformal-flow and weak-flow foundations in \cite{ch05:Bray2001,ch05:HuiskenIlmanen2001} supply the complementary mass--area framework. These analytic mechanisms are combined here with the geometry of the Riemannian Penrose inequality.

\subsection{Motivation and challenges}
\label{ch16:subsection:motivation-challenges}

Two different limits have to be controlled. The mass is a flux on a fixed smooth end, whereas the horizon area is attached to a compact interior boundary. A general smoothing family is useful precisely when its regularized exteriors satisfy a smooth Penrose theorem and these two quantities converge. Within this framework, exponential cutoff supplies additional quantitative structure: an exact mass transformation, separate singular-layer errors, and, when strengthened by uniform harmonic compactness, a limiting harmonic frame. The three-dimensional Hawking-mass and weak-flow calculations constitute a distinct specialization of the general theory.

\subsection{Statement of main results}
\label{ch16:subsection:main-results}
The main statements use the following geometric quantities and convergence hypotheses. Let $\omega_{n-1}$ denote the area of the unit sphere $\mathbb S^{n-1}$. For every $A\geq0$, the $n$-dimensional irreducible-mass functional is
\begin{equation}
\label{ch16:equation:irreducible-mass-functional}
\mathcal I_n(A):=\frac12\left(\frac{A}{\omega_{n-1}}\right)^{(n-2)/(n-1)},
\qquad n\geq3.
\end{equation}
Thus $\mathcal I_3(A)=\sqrt{A/(16\pi)}$, and the Schwarzschild exterior satisfies $m_{\mathrm{ADM}}=\mathcal I_n(A)$.

\begin{definition}\label{ch16:defn:singular-asymptotically-flat-general}
A smooth $n$-dimensional manifold $M^n$, where $n\geq3$, equipped with a continuous Riemannian metric $g$, is called asymptotically flat with compact closed hypersurface singularities if:
\begin{itemize}
\item[(i)] $M$ is connected, and the continuous metric $g$ induces a complete length metric on $M$;
\item[(ii)] there is a compact singular set $\mathcal S=\bigcup_{i=1}^k\mathcal H_i$, a finite union of mutually disjoint compact closed two-sided hypersurfaces, such that $g$ is smooth on $M^n\setminus\mathcal S$;
\item[(iii)] there are a compact set $K\supset\mathcal S$ and a diffeomorphism $\Phi:M\setminus K\to\mathbb R^n\setminus\overline{B_{R_0}}$ onto one asymptotically flat end;
\item[(iv)] in this chart the metric satisfies the asymptotic decay in Definition \ref{ch16:defn:asymptotically-flat-manifold} with exponent $\tau>(n-2)/2$;
\item[(v)] the scalar curvature satisfies $R_g\in L^1(M^n\setminus\mathcal S)$;
\item[(vi)] the metric extends across $\mathcal S$ as a continuous positive-definite metric: $g\in C^0(M^n)\cap C^\infty(M^n\setminus\mathcal S)$.
\end{itemize}
A component $\mathcal H_i$ is essential if a $C^2$ extension fails across at least one of its points, and removable if a $C^2$ extension exists across every point of that component.
\end{definition}

Let $E\subset M$ be an exterior with a compact Caccioppoli boundary $\Sigma=\partial E$ in the sense of \cite[Definitions 1.1 and 2.1]{ch16:BiZhu2026}. We use the canonical open representative of $E$ and Bi--Zhu's convention that $\mathcal H^{n-1}_g(\Sigma)$ denotes the measure of the reduced boundary. Write $A:=\mathcal H^{n-1}_g(\Sigma)$. In particular, the target boundary may have a nonempty singular part. We formulate the closure principle using the following three hypotheses.
\begin{itemize}
\item[\textup{(H1)}]\label{ch16:hyp:singular-setting} The pair $(M^n,g)$ satisfies Definition \ref{ch16:defn:singular-asymptotically-flat-general}, and $m_{\mathrm{ADM}}(g)$ is evaluated in its fixed smooth asymptotic chart.
\item[\textup{(H2)}]\label{ch16:hyp:geometric-admissibility} There are smooth complete asymptotically flat exteriors $(E_k,g_k)$ with nonnegative scalar curvature and compact boundaries $\Sigma_k=\partial E_k$ such that every $\Sigma_k$ is an almost-minimizing Caccioppoli boundary, is the outermost $g_k$-minimizing enclosure of itself, has $g_k$-minimal regular part, and, for some $\eta_k\in(0,1)$, admits a $C^{2,\eta_k}$ Riemannian extension of $g_k$ across $\Sigma_k$.
\item[\textup{(H3)}]\label{ch16:hyp:mass-area-convergence} The masses and horizon areas of the exteriors in \hyperref[ch16:hyp:geometric-admissibility]{H2} satisfy
\begin{equation}
\label{ch16:equation:hyp-mass-convergence}
m_k:=m_{\mathrm{ADM}}(g_k)\longrightarrow m_{\mathrm{ADM}}(g)
\end{equation}
and
\begin{equation}
\label{ch16:equation:hyp-area-convergence}
A_k:=\mathcal H^{n-1}_{g_k}(\Sigma_k)\longrightarrow A.
\end{equation}
\end{itemize}

\begin{theorem}
\label{ch16:theorem:singular-penrose-nd}
Assume \hyperref[ch16:hyp:singular-setting]{H1}--\hyperref[ch16:hyp:mass-area-convergence]{H3}. Then
\begin{equation}
\label{ch16:equation:singular-penrose-nd}
m_{\mathrm{ADM}}(g)\geq\mathcal I_n(A)
=\frac12\left(\frac{\mathcal H^{n-1}_g(\Sigma)}{\omega_{n-1}}\right)^{(n-2)/(n-1)}.
\end{equation}
\end{theorem}

\begin{remark}
\label{ch16:remark:singular-literature-scope}
Theorem \ref{ch16:theorem:singular-penrose-nd} provides a sufficient closure criterion in every dimension for smoothing families satisfying \hyperref[ch16:hyp:geometric-admissibility]{H2}--\hyperref[ch16:hyp:mass-area-convergence]{H3}. The conclusion is independent of the choice of truncation parameters. Theorem \ref{ch16:theorem:intrinsic-log-radial-penrose} later supplies a constructive realization of these hypotheses, including the smooth family itself. When the original pair itself belongs to the smooth fixed-parameter class, the constant geometric sequence recovers the corresponding Bi--Zhu statement, including Caccioppoli boundaries with nonempty singular part. At each fixed parameter, Theorem \ref{ch16:theorem:penrose-total-area} applies to the approximating exterior. The mass and area limits then establish the stated bound for the numerical area of the target boundary. The closure accommodates approximating schemes whose regularized geometry, fixed-end mass, and compact horizon area are controlled separately.

Huisken--Ilmanen, on the one hand, and Agostiniani, Mantegazza, Mazzieri, and Oronzio, on the other, treat connected three-dimensional horizons by weak inverse mean curvature flow and nonlinear potentials, respectively \cite{ch05:HuiskenIlmanen2001,ch05:AgostinianiPenrose2022}. Bray's conformal flow controls total area in dimension three, Bray--Lee treats dimensions below eight, and Bi--Zhu establishes the smooth all-dimensional Caccioppoli-boundary theorem used at each fixed parameter \cite{ch05:Bray2001,ch05:BrayLee2009,ch16:BiZhu2026}. The resulting singular closure holds in every dimension and admits a quantitative realization by exponential cutoff.

A useful sufficient condition related to Zhang's singular Penrose theory has the following requirements \cite[Theorem 1.1, Theorem 2.1, Definition 2.3, and Section 3]{ch16:Zhang2026}: the dimension satisfies $3\leq n\leq7$; the metric belongs to $W^{1,p}_{\mathrm{loc}}$ for some $p>n$ and is smooth away from a compact singular set $S$; the boundary is minimal and strictly outer-minimizing; the scalar curvature is nonnegative away from $S$; and the $(n-2)$-dimensional lower Minkowski content of $S$ is finite. The required zero-content input follows from a direct tubular-volume comparison. If $|S_\varepsilon|$ denotes the volume of the $\varepsilon$-tubular neighborhood, finiteness of the lower content provides a sequence $\varepsilon_j\downarrow0$ with $|S_{\varepsilon_j}|=O(\varepsilon_j^2)$. Hence
\begin{equation}
\label{ch16:equation:zhang-content-comparison}
\frac{|S_{\varepsilon_j}|}{\varepsilon_j^{1+n/p}}
=\frac{|S_{\varepsilon_j}|}{\varepsilon_j^2}\varepsilon_j^{1-n/p}\longrightarrow0,
\qquad p>n,
\end{equation}
Consequently, the $(n-1-n/p)$-dimensional lower Minkowski content is zero. A continuous, locally uniformly positive-definite metric changes this ratio only by bounded comparison constants. Thus the stated finite-content hypothesis supplies the zero-content input used in Zhang's theory. By comparison, the continuous metrics considered here are smooth outside mutually disjoint compact two-sided singular hypersurfaces, and their mean-curvature jumps appear as distributional scalar-curvature measures in every dimension $n\geq3$. Fogagnolo--Gatti--Pluda prove a three-dimensional isoperimetric Penrose inequality for continuous metrics under their IMCF scalar-curvature condition. Their hypotheses also include $H_2(M,\mathbb Z)=0$, a Euclidean isoperimetric inequality, and a strictly outward-minimizing boundary with vanishing continuous variational mean curvature \cite[Theorem 1.3]{ch16:FGP2026}. Their mass is the isoperimetric mass, whereas Theorem \ref{ch16:theorem:singular-penrose-nd} controls the ADM flux on a fixed smooth end in every dimension. Theorem \ref{ch16:theorem:intrinsic-log-radial-penrose} additionally constructs the required geometric admissibility and area convergence within the log-radial class.

For connected smooth three-dimensional metrics, Benatti--Fogagnolo--Mazzieri reach the optimal $C^1_\tau$ decay range and identify ADM and isoperimetric masses \cite{ch16:BFM2025}. Their Theorem 1.1 also serves as an alternative fixed-parameter input here. On the chosen one-ended exterior, the $C^2$ end asymptotics in Definition \ref{ch16:defn:singular-asymptotically-flat-general} imply the required $C^1_\tau$ asymptotics for each fixed regularized metric. Consequently, when each regularized three-dimensional exterior has nonnegative scalar curvature and a connected smooth closed outermost minimal boundary, the same mass-area chain applies throughout $\tau>1/2$. The diagonal argument then combines this smooth decay range with singular-layer transfer. Lam's graphical theorem also holds in all dimensions through a divergence identity and Aleksandrov--Fenchel inequalities \cite{ch05:Lam2011}; the regularized exteriors considered here need not be graphical. Miao's corner smoothing uses the jump condition $H(\Sigma,g^-)\geq H(\Sigma,g^+)$, while his localized Penrose inequality relates horizon area to data on a compact outer boundary \cite{ch16:Miao2002,ch16:Miao2009}. In the cutoff construction below, prescribed singular layers determine the transition regions, the end mass changes by an exact scale, and geometric admissibility and area convergence enter as separate hypotheses.
\end{remark}

The exponential construction below isolates the mass part of \hyperref[ch16:hyp:mass-area-convergence]{H3}. For any metric $h$ with a convergent ADM flux in the fixed chart $\Phi$, we write $\mathfrak m_\Phi(h)$ for the normalized flux in Definition \ref{ch16:defn:adm-mass}. This charted notation allows a constant asymptotic factor in $h$. Whenever $h-\delta$ satisfies the decay of Definition \ref{ch16:defn:asymptotically-flat-manifold}, it agrees with $m_{\mathrm{ADM}}(h)$. For $R\geq1$ and $\alpha>0$, the general outer truncation is
\begin{equation}
\label{ch16:equation:general-outer-truncation}
\varphi_{R;\alpha}
=1-\lambda R^{-\alpha}\left(1-e^{-R^\alpha d_g^2}\right),
\end{equation}
where $\lambda$ and $d_g$ are fixed by Definition \ref{ch16:defn:exponential-truncation}. For pairwise disjoint singular hypersurfaces, the separated inner cutoffs $\chi_{\epsilon_i}^{(i)}$ of Definition \ref{ch16:defn:double-layer-exponential-truncation} have pairwise disjoint transition layers. We define
\begin{equation}
\label{ch16:equation:general-multiscale-cutoff}
\Psi_{\vec\epsilon,R;\alpha}
:=\Psi_{\epsilon_1,\dots,\epsilon_N,R;\alpha}
=\varphi_{R;\alpha}\prod_{i=1}^N\chi_{\epsilon_i}^{(i)}
\end{equation}
and the associated regularized metric
\begin{equation}
\label{ch16:equation:general-multiscale-metric}
g_{\vec\epsilon,R;\alpha}
=\Psi_{\vec\epsilon,R;\alpha}^2g+(1-\Psi_{\vec\epsilon,R;\alpha}^2)\delta.
\end{equation}

\begin{theorem}
\label{ch16:theorem:series-ii-mass-law}
Let $(M^n,g)$ have a finite ADM flux in a fixed $C^2$ asymptotically flat chart, and let $\delta$ be a smooth complete background metric equal to the Euclidean metric on that end. For every $\alpha>0$, every $R\geq1$, and every finite collection of sufficiently small inner scales, the metric \eqref{ch16:equation:general-multiscale-metric} satisfies
\begin{equation}
\label{ch16:equation:series-ii-mass-law}
\mathfrak m_\Phi(g_{\vec\epsilon,R;\alpha})
=(1-R^{-\alpha})^2\mathfrak m_\Phi(g).
\end{equation}
Consequently, the charted fluxes satisfy $\mathfrak m_\Phi(g_{\vec\epsilon_j,R_j;\alpha})\to m_{\mathrm{ADM}}(g)$ whenever $R_j\to\infty$, independently of the inner scales.
\end{theorem}

\begin{remark}
\label{ch16:remark:series-ii-analytic-innovation}
The Gaussian term preserves the fixed asymptotically flat chart. On the end every inner cutoff equals one, and
\begin{equation*}
g_{\vec\epsilon,R;\alpha}-\delta
=\varphi_{R;\alpha}^2(g-\delta).
\end{equation*}
At spatial infinity, $\varphi_{R;\alpha}\to a_R:=1-R^{-\alpha}$ and $g-\delta\to0$, and hence the regularized metric tends to $\delta$ in the original asymptotic coordinates. Its nonconstant Gaussian part has zero ADM flux, while every inner cutoff is invisible on the end. The value $\alpha=3$ recovers the fixed-chart mass law of the first paper. Allowing arbitrary $\alpha>0$ produces a family of source-error rates, and separated inner layers turn the truncation error into a finite sum.

For a metric $h$ in a fixed coordinate chart, let $Q_h$ denote its ADM integrand. The truncation rule yields $Q_{g_{\vec\epsilon,R;\alpha}}=a_R^2Q_g+\mathcal Q_{\mathrm{Gauss}}$, where $\mathcal Q_{\mathrm{Gauss}}$ has vanishing flux for each fixed $R$. Taking the flux limit in the same asymptotically flat chart yields the fixed-chart ADM mass law
\begin{equation}
\label{ch16:equation:series-ii-fixed-mass-law}
m_{\mathrm{ADM}}(g_{\vec\epsilon,R;\alpha})
=a_R^2m_{\mathrm{ADM}}(g)
=(1-R^{-\alpha})^2m_{\mathrm{ADM}}(g).
\end{equation}
For $R>1$, the modified harmonic construction multiplies the leading cutoff term $x_i\varphi_{R;\alpha}$ by $a_R^{-1}$ in the fixed metric chart. For each fixed $\alpha>0$, this factor is at most $(1-2^{-\alpha})^{-1}$ when $R\geq2$. Consequently, their leading term at infinity is $x_i$, and the standard sharp mass identity applies directly to $g_{\vec\epsilon,R;\alpha}$. This function normalization leaves the metric, horizon areas, capacities, completeness, curvature signs, minimality, and the outermost-enclosure property unchanged. In particular, Theorem \ref{ch16:theorem:series-ii-mass-law} supplies the mass convergence in Theorem \ref{ch16:theorem:singular-penrose-nd}; the convergence $R_j\to\infty$ suffices uniformly in the inner scales. Regularized admissibility in \hyperref[ch16:hyp:geometric-admissibility]{H2} and area convergence in \eqref{ch16:equation:hyp-area-convergence} then complete the geometric input for the singular closure.
\end{remark}

\begin{theorem}
\label{ch16:theorem:penrose-total-area}
For every integer $n\geq3$, let $(E^n,g)$ be a smooth complete asymptotically flat manifold with nonnegative scalar curvature and a compact almost-minimizing Caccioppoli boundary $\Sigma=\partial E$, in the sense of \cite[Definitions 1.1 and 2.1]{ch16:BiZhu2026}. Assume that $\Sigma$ is the outermost $g$-minimizing enclosure of itself, that its regular part is $g$-minimal, and that, for some $\eta\in(0,1)$, the metric $g$ admits a $C^{2,\eta}$ Riemannian extension across $\Sigma$. Then
\begin{equation}
\label{ch16:equation:penrose-total-area}
m_{\mathrm{ADM}}(g)\geq\mathcal I_n\!\left(\mathcal H^{n-1}_g(\Sigma)\right).
\end{equation}
Equality holds if and only if $(E,g)$ is isometric to a Riemannian Schwarzschild exterior.
\end{theorem}

\begin{remark}
\label{ch16:remark:total-area-dimensional-relation}
Theorem \ref{ch16:theorem:penrose-total-area} is Bi--Zhu's Theorem 1.2, with $n\omega_n$ rewritten as the unit-sphere area $\omega_{n-1}$ \cite{ch16:BiZhu2026}. In dimension three it specializes to Bray's total-area inequality
\begin{equation}
\label{ch16:equation:penrose-total-area-3d}
m_{\mathrm{ADM}}(g)\geq\sqrt{\frac{\sum_{j=1}^N|\Sigma_j|_g}{16\pi}}.
\end{equation}
Bray--Lee proved the corresponding smooth result for $3\leq n\leq7$ \cite{ch05:BrayLee2009}. Theorem \ref{ch16:theorem:singular-penrose-nd} applies the fixed-parameter inequality and transports it through H1--H3 singular limits.
\end{remark}

Capacitary potentials provide a complementary closure based on a distinct geometric quantity. We adopt the normalization of Bi--Zhu's mass--capacity analysis \cite[Proposition 3.6]{ch16:BiZhu2026}.

\begin{definition}
\label{ch16:defn:regularized-capacity}
For an exterior $(E_k,g_k)$ satisfying \hyperref[ch16:hyp:geometric-admissibility]{H2}, let $w_k$ be its capacitary potential, namely
\begin{equation}
\label{ch16:equation:regularized-capacity-potential}
\Delta_{g_k}w_k=0\quad\text{in }\operatorname{int}E_k,
\qquad w_k=1\quad\text{on }\Sigma_k,
\qquad w_k(x)\longrightarrow0\quad\text{as }|x|\to\infty.
\end{equation}
Its normalized capacity is
\begin{equation}
\label{ch16:equation:regularized-capacity}
c_k:=c(\Sigma_k,g_k)
=\frac{1}{n(n-2)\omega_n}
\int_{E_k}|\nabla_{g_k}w_k|_{g_k}^2\,dV_{g_k}.
\end{equation}
\end{definition}

The capacity-based closure uses the following mass and capacity limits.
\begin{itemize}
\item[\textup{(H4)}]\label{ch16:hyp:capacity-convergence} There is a nonnegative number $\mathfrak c$ such that the exteriors in \hyperref[ch16:hyp:geometric-admissibility]{H2} satisfy
\begin{equation}
\label{ch16:equation:hyp-capacity-convergence}
m_k=m_{\mathrm{ADM}}(g_k)\longrightarrow m_{\mathrm{ADM}}(g),
\qquad
c_k=c(\Sigma_k,g_k)\longrightarrow\mathfrak c.
\end{equation}
\end{itemize}

\begin{theorem}
\label{ch16:theorem:singular-capacity-nd}
Assume \hyperref[ch16:hyp:singular-setting]{H1}, \hyperref[ch16:hyp:geometric-admissibility]{H2}, and \hyperref[ch16:hyp:capacity-convergence]{H4}. Then
\begin{equation}
\label{ch16:equation:singular-capacity-nd}
m_{\mathrm{ADM}}(g)\geq\mathfrak c.
\end{equation}
\end{theorem}

\begin{remark}
\label{ch16:remark:capacity-complementarity}
The area and capacity closures have independent proofs and provide complementary lower bounds for the same fixed-end ADM mass. The capacity closure likewise starts from Bi--Zhu's Proposition 3.6 \cite{ch16:BiZhu2026}. If the original pair itself is smooth and geometrically admissible, the constant geometric sequence recovers that mass--capacity inequality directly. Here $\mathfrak c$ is the normalized capacity associated with the chosen approximating family; when the capacitary potentials also converge in the appropriate variational sense, it may be identified with the capacity of the target boundary. In the log-radial class this identification is made explicit by \eqref{ch16:equation:log-radial-capacity-limit}. The capacity conclusion is free of truncation parameters. Bi's subsequent mass--capacity rigidity theorem characterizes equality for complete asymptotically flat manifolds with arbitrary ends \cite[Theorem 1.1]{ch16:BiMassCapacity2026}. Freire--Schwartz's smooth conformally flat theorem uses Euclidean mean-convexity and its stated alternative boundary hypotheses \cite[Theorem 1]{ch16:FreireSchwartz2014}. Those fixed-parameter results address different geometric settings. The present closure starts from Bi--Zhu's Caccioppoli-boundary input and transports the numerical mass--capacity inequality through the compact-boundary limit $\mathfrak c=\lim_kc_k$ under H4.
\end{remark}

\begin{remark}
\label{ch16:remark:why-flow-defect-is-needed}
The three-dimensional connected-horizon theory is a specialization of the mass-area formula. Since $\omega_2=4\pi$, the right side becomes $\sqrt{A/(16\pi)}$. Under the stronger $C^2_1$ end hypotheses, the quadratic Ricci lower bound, and the exterior-region hypothesis of Theorem \ref{ch16:theorem:penrose-connected}, Huisken--Ilmanen's weak flow also establishes the connected-component inequality and Schwarzschild rigidity \cite{ch05:HuiskenIlmanen2001}. For signed regularized scalar curvature, the smooth intervals and minimizing-hull jumps yield
\begin{equation*}
m_{\epsilon,R}\geq\sqrt{\frac{A_{\epsilon,R}}{16\pi}}-c_0\mathcal D_{\epsilon,R},
\qquad c_0=(64\pi^{3/2})^{-1}.
\end{equation*}
This additional three-dimensional branch quantifies the loss through the integrated negative-curvature defect. The all-dimensional inequality \eqref{ch16:equation:singular-penrose-nd} relies on regularized nonnegative scalar curvature, whereas the two-dimensional Gauss--Bonnet mechanism belongs specifically to the three-dimensional branch.
\end{remark}

An intrinsic singular class makes the geometric admissibility and both numerical limits explicit. Throughout this part, we write
\begin{equation}
\label{ch16:equation:log-radial-kappa}
\kappa_n:=\frac{n-2}{2},
\qquad
t=\log r,
\qquad
u(r)=v(\log r).
\end{equation}
The variable $t$ makes both the superharmonic operator and the area-profile derivative compatible with convolution.

\begin{definition}
\label{ch16:defn:log-radial-singular-class}
A function $v:\mathbb R\to(0,\infty)$ is called log-radially admissible in dimension $n$ if it satisfies the following conditions.
\begin{itemize}
\item[(i)] $v$ is continuous and smooth away from a finite set $\mathcal T\subset\mathbb R$, and has finite one-sided first and second derivatives at every point of $\mathcal T$.
\item[(ii)] There is a constant $a>0$ for which the following expansion holds for $j=0,1,2$ as $t\to\infty$:
\begin{equation}
\label{ch16:equation:log-radial-asymptotic}
v^{(j)}(t)
=\frac{d^j}{dt^j}\left(1+a e^{-(n-2)t}\right)
+O\!\left(e^{-(n-1)t}\right).
\end{equation}
\item[(iii)] The following distributional inequality holds on $\mathbb R$:
\begin{equation}
\label{ch16:equation:log-radial-superharmonic}
-\left(v''+(n-2)v'\right)\geq0.
\end{equation}
\item[(iv)] The area-profile function
\begin{equation}
\label{ch16:equation:log-radial-q-definition}
q:=v'+\kappa_n v
\end{equation}
has a zero at a regular time $t_h\notin\mathcal T$, with $q<0$ on $(-\infty,t_h)\setminus\mathcal T$ and $q>0$ on $(t_h,\infty)\setminus\mathcal T$.
\end{itemize}
Choose a regular time $t_-<t_h$ and put $r_-:=e^{t_-}$. The associated singular metric is defined on the one-ended exterior with compact inner boundary:
\begin{equation}
\label{ch16:equation:log-radial-singular-metric}
M:=\{r\geq r_-\},
\qquad
g=u^{4/(n-2)}g_{\mathrm{euc}}
\quad\text{on }M.
\end{equation}
The distinguished sphere and exterior are
\begin{equation}
\label{ch16:equation:log-radial-target-exterior}
r_h:=e^{t_h},
\qquad
\Sigma:=\{r=r_h\},
\qquad
E:=\{r\geq r_h\}.
\end{equation}
\end{definition}

\begin{theorem}
\label{ch16:theorem:intrinsic-log-radial-penrose}
Let $v$ be log-radially admissible in dimension $n\geq3$. Define the associated geometric data by Definition \ref{ch16:defn:log-radial-singular-class}. Then $(M,g)$ satisfies \hyperref[ch16:hyp:singular-setting]{H1}, and the following conclusions hold.
\begin{itemize}
\item[(i)] The boundary $\Sigma$ is the outermost $g$-minimizing enclosure of itself. There is an explicit sequence of smooth radial conformal exteriors $(E_k,g_k)$ satisfying \hyperref[ch16:hyp:geometric-admissibility]{H2}, whose boundaries $\Sigma_k$ are smooth outermost minimizing minimal spheres, and whose masses and areas satisfy
\begin{equation}
\label{ch16:equation:intrinsic-log-radial-limits}
m_{\mathrm{ADM}}(g_k)\longrightarrow m_{\mathrm{ADM}}(g)=2a,
\qquad
\mathcal H^{n-1}_{g_k}(\Sigma_k)\longrightarrow
\mathcal H^{n-1}_g(\Sigma)=:A.
\end{equation}
\item[(ii)] The original singular exterior obeys
\begin{equation}
\label{ch16:equation:intrinsic-log-radial-penrose}
m_{\mathrm{ADM}}(g)\geq\mathcal I_n(A).
\end{equation}
\item[(iii)] Equality in \eqref{ch16:equation:intrinsic-log-radial-penrose} holds if and only if
\begin{equation}
\label{ch16:equation:intrinsic-log-radial-rigidity}
v(t)=1+a e^{-(n-2)t}
\quad\text{for every }t\geq t_h,
\qquad
a=e^{(n-2)t_h}.
\end{equation}
In the equality case the exterior $(E,g)$ is isometric to a Riemannian Schwarzschild exterior.
\end{itemize}
\end{theorem}

\begin{theorem}
\label{ch16:theorem:unified-multiscale-truncation}
Let $M^n$ be a connected smooth manifold with a continuous Riemannian metric $g$ inducing a complete length metric. Suppose that $g$ is smooth away from $\mathcal S=\bigcup_{i=1}^N\mathcal S_i$, where the $\mathcal S_i$ are pairwise disjoint compact closed two-sided hypersurfaces, and that a fixed exterior coordinate chart satisfies the asymptotic decay of Definition \ref{ch16:defn:asymptotically-flat-manifold}. Let $\delta$ be a smooth complete background metric equal to the Euclidean metric on that end, and suppose that
\begin{equation*}
c_0\delta\leq g\leq C_0\delta
\end{equation*}
holds globally for constants $0<c_0\leq C_0$. For every $\alpha>0$, the multi-scale construction \eqref{ch16:equation:general-multiscale-cutoff}--\eqref{ch16:equation:general-multiscale-metric} has the following properties.
\begin{itemize}
\item[(i)] Each regularized metric is smooth and complete, and equals $\delta$ near each singular hypersurface.
\item[(ii)] The charted flux law \eqref{ch16:equation:series-ii-mass-law} and the fixed-chart ADM mass law \eqref{ch16:equation:series-ii-fixed-mass-law} hold independently of all inner scales.
\item[(iii)] For each fixed $\alpha>0$ and $R>1$, the weighted existence theory in Proposition \ref{ch16:proposition:modified-harmonic-existence} applies. For $R\geq2$, its constants are independent of $R$ and all inner scales, but may depend on the fixed $\alpha$, provided that the $C^2$ end asymptotics, the weighted isomorphism estimates, and the weighted source estimates are uniform in $R$ and the inner scales. The compactness theory applies if, in addition, the uniform ellipticity and coefficient bounds on every fixed compact subset of $M\setminus\mathcal S$, together with the weighted and local $H^1$ norms of the modified harmonic functions, are independent of $R$ and the inner scales.
\item[(iv)] The total Bochner error is the sum of one outer error, the $N$ singular-layer errors, and one boundary-replacement error.
\end{itemize}
\end{theorem}

\begin{remark}
\label{ch16:remark:unified-multiscale-introduction}
The multiscale construction combines the analytic mechanisms developed above. The exact mass law holds for every finite collection of separated singular layers and every $\alpha>0$, while the error decomposition keeps the outer Gaussian scale, the individual singular layers, and the boundary replacement separate. Its analytic inputs are the companion double-layer cutoff in \cite[Definition 2.14]{zeng:ch15} and the separated multilayer construction in \cite[Proposition 3.13]{zeng:ch15}, formulated here with a general outer exponent and a finite family. The detailed derivative and error estimates appear in Section \ref{ch16:section:functional-multiscale}.
\end{remark}

For a closed two-dimensional surface $S$, we use the Hawking mass
\begin{equation}
\label{ch16:equation:hawking-mass-definition}
m_H(S)=\sqrt{\frac{|S|}{16\pi}}
\left(1-\frac1{16\pi}\int_S H^2\,dA\right).
\end{equation}
The negative part of a scalar function is $f^-:=\max\{0,-f\}$. For each regularized exterior, the symbol $\Sigma_{\epsilon,R}$ denotes its selected connected outermost minimal boundary, and we write
\begin{equation}
\label{ch16:equation:intro-regularized-data}
A_{\epsilon,R}:=|\Sigma_{\epsilon,R}|_{g_{\epsilon,R}},
\qquad
m_{\epsilon,R}:=m_{\mathrm{ADM}}(g_{\epsilon,R}),
\end{equation}

\begin{definition}
\label{ch16:defn:flow-defect-condition}
Let $\{\Sigma_{t;\epsilon,R}\}_{t\geq0}$ be the regularized Huisken--Ilmanen flow starting from $\Sigma_{\epsilon,R}$, with connected flow leaves. Define
\begin{equation}
\label{ch16:equation:flow-defect-regularized}
\mathcal D_{\epsilon,R}
:=A_{\epsilon,R}^{1/2}\int_0^\infty e^{t/2}
\int_{\Sigma_{t;\epsilon,R}}R_{g_{\epsilon,R}}^-\,dA_t\,dt,
\end{equation}
interpreted as the limit of finite-time integrals on smooth intervals, with nonnegative jump contributions omitted from the defect. The family is admissible if each regularized flow exhausts its exterior and satisfies the terminal upper bound
\begin{equation}
\label{ch16:equation:uniform-terminal-control}
\limsup_{T\to\infty}m_H(\Sigma_{T;\epsilon,R})
\leq m_{\epsilon,R}
\qquad\text{for every fixed }(\epsilon,R),
\end{equation}
and if the diagonal sequence satisfies
\begin{equation}
\label{ch16:equation:vanishing-flow-defect}
\lim_{j\to\infty}\mathcal D_{\epsilon_j,R_j}=0.
\end{equation}
Admissibility uses the terminal upper bound \eqref{ch16:equation:uniform-terminal-control} together with the integrated defect limit \eqref{ch16:equation:vanishing-flow-defect}.
\end{definition}

\begin{remark}
\label{ch16:remark:signed-defect-definition-introduction}
The defect is an integral along the weak flow rather than a pointwise curvature bound. Its exponential weight comes from the area law $|\Sigma_t|=|\Sigma_0|e^t$. The terminal condition is the exact upper bound used in the Huisken--Ilmanen theory \cite{ch05:HuiskenIlmanen2001}. The weak-flow and diagonal-limit calculations in Section \ref{ch16:section:singular-pmt} use these conventions.
\end{remark}

\begin{theorem}
\label{ch16:theorem:singular-penrose}
Let $(E^3,g)$ be asymptotically flat with compact closed hypersurface singularities in the sense of Definition \ref{ch16:defn:singular-asymptotically-flat-general}, with $\tau\geq1$ on the fixed smooth end. Let $\Sigma=\partial E$ lie in the regular region and be connected and outer minimizing. Assume $R_g\geq0$ on the regular domain. Suppose that a diagonal sequence satisfies the regularized horizon existence and area convergence, weak-flow existence and terminal control, and vanishing-defect conditions of Definition \ref{ch16:defn:flow-defect-condition}. Then
\begin{equation*}
m_{\mathrm{ADM}}(g)\geq\sqrt{\frac{|\Sigma|_g}{16\pi}}.
\end{equation*}
If every regularized metric has nonnegative scalar curvature, then the flow defect vanishes identically.
\end{theorem}

\begin{remark}
\label{ch16:remark:signed-defect-introduction}
The theorem transfers a weak-flow inequality to a singular limit while retaining the explicit signed-curvature budget. In the nonnegative-scalar branch the defect is zero, and the terminal condition becomes the standard Huisken--Ilmanen estimate \cite{ch05:HuiskenIlmanen2001}. The approximation argument is distinct from the continuous-metric isoperimetric formulation of Fogagnolo--Gatti--Pluda \cite[Theorem 1.3]{ch16:FGP2026}: here the conclusion concerns the fixed-end ADM flux, with the mass factor supplied by exponential cutoff. The full proof in Section \ref{ch16:section:singular-pmt} includes the smooth-interval integration, the jump terms, and the diagonal limit.
\end{remark}

\begin{remark}
\label{ch16:remark:intrinsic-curvature-jump}
Condition \eqref{ch16:equation:log-radial-superharmonic} is the distributional form of $R_g\geq0$. At a singular sphere, it is equivalent to the inward mean-curvature jump condition used in Miao's smoothing theory \cite{ch16:Miao2002}. The precise constant and sign are derived in Lemma \ref{ch16:lemma:log-radial-distributional-curvature}. Condition \eqref{ch16:equation:log-radial-q-definition} is an intrinsic test for the initial horizon: its sign is exactly the sign of the mean curvature of the coordinate spheres.
\end{remark}

\begin{remark}
\label{ch16:remark:intrinsic-singular-literature}
The log-radial class admits finitely many essential compact singular hypersurfaces in every dimension. A compact hypersurface of nonzero $(n-1)$-area does not have finite $(n-2)$-dimensional Minkowski content. The finite-content sufficient condition and the comparison \eqref{ch16:equation:zhang-content-comparison} address lower-dimensional singular sets, whereas the log-radial class admits codimension-one singular layers whose distributional surface terms are controlled by the mean-curvature jump \cite{ch16:Zhang2026}. Fogagnolo--Gatti--Pluda use three-dimensional IMCF and isoperimetric hypotheses for continuous metrics \cite[Theorem 1.3]{ch16:FGP2026}; Definition \ref{ch16:defn:log-radial-singular-class} supplies the functions from which smoothings, outermost minimizing boundaries, and area convergence are constructed. Rotational symmetry has a long history in this problem, including the classical smooth spherically symmetric inequality and the near-equality work of Lee--Sormani \cite{ch05:Lam2011,ch16:LeeSormani2012}. Bray--Iga formulated the sharp conformally flat problem in terms of superharmonic functions and proved a suboptimal three-dimensional version \cite[Conjecture 1.2 and Theorem 2.2]{ch16:BrayIga2002}. The additional input here is the distributional singular class with finitely many curvature atoms. The logarithmic variable is adapted to mollification: convolution preserves distributional superharmonicity and the area-profile sign, leading to explicit smoothings and an equality criterion on the singular metric. Proposition \ref{ch16:proposition:explicit-shell-example} produces a non-Schwarzschild example with an essential singular sphere.
\end{remark}

\begin{remark}
\label{ch16:remark:intrinsic-rigidity-mechanism}
The rigidity in Theorem \ref{ch16:theorem:intrinsic-log-radial-penrose} is proved on the singular metric itself. With $z=e^{\kappa_n t}v$, the quantity $\kappa_n^2z^2-(z')^2$ is nondecreasing on the exterior, including at every mean-curvature jump. Its terminal value is $4\kappa_n^2a$, while its horizon value is $\kappa_n^2z(t_h)^2$. Equality forces the radial Euler--Lagrange equation and the Schwarzschild formula. This supplies a direct equality analysis in addition to the general closure inequality.
\end{remark}

\begin{remark}
\label{ch16:remark:corner-rigidity-comparison}
McCormick--Miao prove the corner Penrose inequality in dimensions $3\leq n\leq7$ under the jump condition $H_-\geq H_+$ and an outer-minimizing minimal boundary \cite[Proposition 3.1]{ch16:McCormickMiao2019}. Shi--Wang--Yu study equality in dimension three under strict stability and strict outer-minimizing, with an additional shape hypothesis for the full Schwarzschild conclusion \cite[Theorem 1.2]{ch16:ShiWangYu2019}. Lu--Miao obtain smoothness across the corner and Schwarzschild rigidity through dimension seven under the mean-curvature condition, strict outer-minimizing, and equality \cite[Theorem 3.1]{ch16:LuMiao2021}. Within this radial conformal class, a rescaled energy yields both the inequality and its equality case in every dimension, while an explicit mollification constructs the required smoothing sequence. Using Miao's smoothing and an approximate nonlinear-potential monotonicity formula, Agostiniani--Karapiperi--Mazzieri produce a unified three-dimensional approach to positive mass and the connected corner Penrose inequality under their stated regularity and topological hypotheses \cite[Theorems 1.3 and 1.4]{ch16:AKM2026}. The radial energy method below extends the energy and equality analysis to arbitrary dimension within its conformal class.
\end{remark}

\subsection{Organization and logical dependencies}
\label{ch16:subsection:organization}
The presentation begins with the fixed asymptotic chart, weighted spaces, and truncation calculus inherited from \cite{zeng:ch15}. These analytic tools establish the harmonic mass identity, the general outer estimates, and the exact mass law. We then turn to Hawking-mass variations and weak-flow jumps as the three-dimensional geometric specialization, before recording the total-area input and its dimensional scope. The final part establishes singular harmonic compactness, passes from fixed-parameter inequalities to area and capacity limits, and constructs the log-radial smoothings with their full equality analysis. A separate three-dimensional argument closes with the signed-defect theorem under its terminal and integrated-curvature hypotheses.

\section{Analytic Foundations and Exponential Cutoffs}

\label{ch16:section:preliminaries}
The asymptotically flat setting, the ADM flux, the cutoff functions, and the weighted spaces used throughout are fixed first. These lemmas enter the mass and rigidity arguments below.
\subsection{Notation Convention}
\label{ch16:subsection:notation-convention}
The following conventions are used throughout tensor calculations and integral estimates.
\begin{itemize}
 \item[(i)] \textit{Manifolds and metrics}: $(M^n, g)$ denotes an $n$-dimensional Riemannian manifold; $g = g_{ij} dx^i dx^j$ is the metric tensor, while $g^{ij}$ denotes its inverse matrix; $\delta_{ij}$ is the Euclidean metric tensor.
 \item[(ii)] \textit{Differential operators}: $\nabla_g = \nabla_i$ is the covariant derivative; $\nabla_g^2 = \nabla_i \nabla_j$ is the Hessian tensor; $\Delta_g = g^{ij} \nabla_i \nabla_j$ is the Laplace--Beltrami operator; $\partial_k = \frac{\partial}{\partial x_k}$ is the Euclidean partial derivative.
 \item[(iii)] \textit{Integrals and volume elements}: $dV_g$ is the Riemannian volume element of $M^n$; $dA$ is the induced volume element on a hypersurface; $B_R:= K \cup \{p \in M^n \setminus K \mid r(p) < R\}$ is the radial coordinate ball, where $K$ is the compact core; $\partial B_R$ is the boundary of $B_R$; $\int_M \cdot dV_g$ denotes integration over the manifold $M$.
 \item[(iv)] \textit{Asymptotic notation}: $f = \mathcal{O}(r^k)$ means there exist $C > 0$ and $R_0 > 0$ such that $|f| \leq C r^k$ for all $r > R_0$; $f \sim g$ means $\lim_{r \to \infty} f/g = 1$; $f=o(r^k)$ means that $f/r^k\to0$ as $r\to\infty$.
 \item[(v)] \textit{Function spaces}: $C_c^\infty(M^n)$ is the space of smooth functions with compact support. The first-order Sobolev space is
\begin{equation*}
H^1(M^n) = \{u \mid u \in L^2(M^n),\ \nabla_g u \in L^2(M^n)\}.
\end{equation*}
The space $C^{k,\alpha}(M^n)$ consists of functions with $k$-th $\alpha$-H\"{o}lder continuous derivatives, and $L^2_{\text{loc}}(M^n)$ denotes the space of locally square-integrable functions.
 \item[(vi)] \textit{Radial function and weight}: $r = \sqrt{\sum_{i=1}^n x_i^2}$ denotes the Euclidean radial coordinate in the asymptotic chart $\Phi: M^n \setminus K \to \mathbb{R}^n \setminus B_{R_0}(0)$. For notational convenience, we extend $r$ to a smooth positive function on the compact core; asymptotic estimates involving $r$ are always understood on the end. It is consistent with the metric decay $g_{ij} = \delta_{ij} + \mathcal{O}(r^{-\tau})$; $\sigma(x) = (1+r(x)^2)^{1/2}$ on $M^n \setminus K$, extended to a smooth function satisfying $\sigma \geq 1$ on all of $M^n$, is the weight function used in the weighted function spaces.
 \item[(vii)] \textit{Curvature tensors and scalars}: $\text{Ric}_g$ is the Ricci curvature tensor; $\text{Ric}_{ij}$ is the component of the Ricci tensor, with the sign convention $\operatorname{Ric}_{jk}=R^{i}{}_{jik}$ used throughout the paper; $R_g$ is the scalar curvature; $|\nabla_g^2 u|^2 = g^{ik}g^{jl}\nabla_i\nabla_j u \cdot \nabla_k\nabla_l u$ is the squared norm of the Hessian.
 \item[(viii)] \textit{Physical energy and mass}: $m_{\text{ADM}}$ is the ADM mass of asymptotically flat manifolds.
 \item[(ix)] \textit{Distance, neighborhoods and singular sets}: $\text{dist}_g(p,S)$ is the geodesic distance from $p$ to a compact set $S$; $d_g$ is the smooth distance-like radial function used in the outer truncation; $N_\epsilon(S) = \{p\in M^n \mid \text{dist}_g(p,S)<\epsilon\}$ is the $\epsilon$-neighborhood of $S$; $\mathcal{H}$ denotes a compact closed hypersurface across which the metric is allowed to have limited regularity; $C(S)$ is the cut locus of $S$; $\mathcal S$ is the singular set of the manifold; $\delta$ also denotes a fixed smooth complete background metric equal to the Euclidean metric on the asymptotic end.
 \item[(x)] \textit{Truncation and cutoff functions}: $\varphi_\beta$ is the single-layer exponential cutoff function; $\psi_{\epsilon,R}$ is the double-layer exponential cutoff function; $\chi_\epsilon$ is the singularity-cutoff component; $\theta\in C^\infty(\mathbb{R})$ is the standard smooth monotone cutoff function.
 \item[(xi)] \textit{Vector fields and normals}: On a coordinate sphere $\partial B_R$ in the original asymptotic chart we denote the Euclidean outward unit normal by $\nu=(\nu^1,\dots,\nu^n)$ and write $\nu^i=x_i/R$. The corresponding directional derivative is $\partial_\nu f:=\nu^i\partial_i f$. On a general smooth hypersurface we denote the outward $g$-unit normal by $\nu_g$ and define $\partial_{\nu_g}f:=\langle\nabla_g f,\nu_g\rangle_g$. The notation $\partial_\nu$ follows the convention specified at each occurrence. On coordinate spheres the comparison of the two normal fields is expressed through their asymptotic error estimates. The Euclidean standard basis is $e_i = (\delta_{i1},\dots,\delta_{in})$.
 \item[(xii)] \textit{Inner products and norms}: $\langle\cdot,\cdot\rangle_g$ is the Riemannian inner product; $|\cdot|_g$ is the norm induced by $g$; $\|\cdot\|_{H^1}$ and $\|\cdot\|_{L^2}$ denote the Sobolev and $L^2$ norms, respectively.
 \item[(xiii)] \textit{Weighted function spaces}: $L^2_{-\delta}(M^n)$ is the weighted $L^2$-space; $H^1_{-\delta}(M^n)$ is the weighted first-order Sobolev space; $W^{2,2}_{-\delta}(M^n) = \{u \in L^2_{-\delta}(M^n) \mid \nabla_g u \in L^2_{-\delta+1}(M^n),\ \nabla_g^2 u \in L^2_{-\delta+2}(M^n)\}$ is the weighted second-order Sobolev space; $L^2_{-\delta+2}(M^n)$ (carrying the weight $\sigma^{-2\delta+4}$) is the natural target space of the Laplace--Beltrami operator acting on $W^{2,2}_{-\delta}(M^n)$.
 \item[(xiv)] \textit{Index convention and constants}: Einstein summation convention (summation over repeated indices); $i,j,k,l = 1,\dots,n$ are spatial indices; $C,C_0,C_1,\dots$ are positive constants which may depend on the dimension, the fixed background metric and compact core, and the decay and weight parameters where relevant, and are uniform with respect to varying radii, regularization parameters, and indices; $\beta,R,\epsilon,\delta$ are analytic parameters.
 \item[(xv)] \textit{Diffeomorphisms and charts}: $\Phi: M^n\setminus K \to \mathbb{R}^n\setminus B_{R_0}(0)$ is the asymptotic coordinate diffeomorphism; $K\subset M^n$ is the compact core of the asymptotically flat manifold; for $R > R_0$, we define the enlarged compact truncation ball by $K_R:= M^n \setminus \Phi^{-1}(\mathbb{R}^n \setminus \overline{B_R(0)}) = K \cup \Phi^{-1}\bigl(\overline{B_R(0)} \setminus B_{R_0}(0)\bigr)$. The coordinate functions $x_i$ of the asymptotic chart are extended arbitrarily to smooth functions inside the compact core $K$ and are regarded as smooth functions on all of $M^n$ in the sequel.
 \item[(xvi)] \textit{Energy and curvature conditions}: SEC (Strong Energy Condition); the quadratic Ricci lower decay bound; the geometric nonnegative Ricci condition $\text{Ric}_g\geq0$.
 \item[(xvii)] \textit{Harmonic function sequences}: for $R>1$ and $a_R=1-R^{-3}$, the function $u_{i,R} = a_R^{-1}x_i\varphi_R + v_{i,R}$ is the modified harmonic function; $v_{i,R}$ is the correction term of the harmonic sequence; $\Delta_g u_{i,R}=0$ means $u_{i,R}$ is harmonic.
\end{itemize}
\subsection{Basic Definitions}
\label{ch16:subsection:basic-definitions}
In this subsection, we define asymptotically flat manifolds, the ADM mass, and the distance-like radial functions used in the truncations. Asymptotically flat manifolds model isolated gravitational systems in general relativity and geometric analysis \cite{ch15:Bartnik1986}.
\begin{definition}\label{ch16:defn:asymptotically-flat-manifold}
 An $n$-dimensional Riemannian manifold $(M^n, g)$ with $n\geq3$ is called asymptotically flat if $(M^n, g)$ is connected and complete and satisfies the following topological and diffeomorphic conditions:
\begin{itemize}
 \item[(i)] There exists a compact subset $K \subset M^n$;
 \item[(ii)] The complement $M^n \setminus K$ is connected;
 \item[(iii)] There exist a positive constant $R_0$ and a diffeomorphism $\Phi$ mapping $M^n \setminus K$ to $\mathbb{R}^n \setminus \overline{B_{R_0}(0)}$, where $\overline{B_{R_0}(0)}$ denotes the closed Euclidean ball centered at the origin with radius $R_0$;
 \item[(iv)] The scalar curvature satisfies $R_g \in L^1(M^n)$.
\end{itemize}
Under the diffeomorphism $\Phi$, we take $(x_1, \dots, x_n)$ as the induced coordinate system, and define the Euclidean radial coordinate as $r = \sqrt{\sum_{i=1}^n x_i^2}$. As $r \to \infty$, the metric tensor and its partial derivatives satisfy the generalized radial decay condition:
\begin{equation}\label{ch16:equation:unified-exponential-decay}
\left|g_{ij}-\delta_{ij}\right|+|x|\left|\partial_k g_{ij}\right|+|x|^{2}\left|\partial_k \partial_l g_{ij}\right| = \mathcal{O}\left(r^{-\tau}\right).
\end{equation}
Here the decay exponent satisfies $\tau > \dfrac{n-2}{2}$.
Here $\delta_{ij}$ denotes the Euclidean metric tensor, and $\partial B_R = \Phi^{-1}(\partial B_R(0)) = \{p \in M^n \mid r(p) = R\}$ for $R > R_0$ denotes the coordinate sphere in $M^n$ of radius $R$.
\end{definition}
\begin{remark}\label{ch16:remark:decay-condition-physical}
The decay condition \eqref{ch16:equation:unified-exponential-decay} ensures that the volume element satisfies $dV_g=(1+\mathcal{O}(r^{-\tau}))\,r^{n-1}\,dr\,d\Omega_{n-1}$, where $d\Omega_{n-1}$ is the volume element of the unit sphere. Both hypotheses of Bartnik's theorem on the well-definedness of the ADM mass, namely the decay order $\tau > \frac{n-2}{2}$ and the integrability $R_g \in L^1(M^n)$, hold under Definition \ref{ch16:defn:asymptotically-flat-manifold}, and the ADM mass is well defined \cite{ch15:Bartnik1986}.
\end{remark}
\begin{definition}\label{ch16:defn:adm-mass}
Let $(M^n, g)$ be an $n$-dimensional asymptotically flat manifold. In the coordinates $\Phi$ of Definition \ref{ch16:defn:asymptotically-flat-manifold}, its ADM mass is defined as:
\begin{equation*}
\begin{aligned}
m_{\text{ADM}}
={}&\admnormalization \lim_{R \to \infty} \int_{\partial B_R}
\sum_{i,j=1}^n \left( \partial_j g_{ij}(x) - \partial_i g_{jj}(x) \right)
\nu^i(x)\,dA(x),
\end{aligned}
\end{equation*}
where:\begin{itemize}
\item[(i)] $\partial B_R = \Phi^{-1}(\partial B_R(0)) = \{p \in M^n \mid r(p) = R\}$ is the coordinate sphere in $M^n$ of radius $R$, identified with the Euclidean sphere $\{x \in \mathbb{R}^n \mid |x| = R\}$ via the asymptotic chart $\Phi$;
 \item[(ii)]$\nu^i(x) = \frac{x_i}{R}$ is the Euclidean outward unit normal vector of the coordinate sphere (asymptotically unit with respect to $g$; uniform notation throughout the paper).
 \item[(iii)]$dA(x)=R^{n-1}d\Omega_{n-1}$ is the Euclidean surface element of the coordinate sphere, with $d\Omega_{n-1}$ denoting the standard angular measure; the $g$-induced element differs from it by a factor $1+\mathcal{O}(R^{-\tau})$, which tends to one and preserves the flux limit \cite{ch15:Bartnik1986}.\end{itemize}
\end{definition}
\subsection{ADM Coordinate Invariance}
\label{ch16:section:adm-chart-invariance}
The first asymptotic input is coordinate invariance. Bartnik's divergence argument applies under precisely the decay and scalar-integrability hypotheses of Definition \ref{ch16:defn:asymptotically-flat-manifold}. We use the following formulation throughout the mass calculations.
We use the following form of the result in \cite[Lemma 2.4]{zeng:ch15}.
\begin{lemma}\label{ch16:lemma:adm-chart-invariance}
Let $(M^n,g)$ satisfy Definition \ref{ch16:defn:asymptotically-flat-manifold}. The ADM flux in Definition \ref{ch16:defn:adm-mass} converges and is independent of the chosen asymptotic coordinate chart.
\end{lemma}

\begin{remark}\label{ch16:remark:asymptotic-unitarity}
On the coordinate sphere $\partial B_R$, the Euclidean outward unit normal $\nu^i=x^i/R$ satisfies
\begin{equation*}
\nu^i g_{ij} \nu^j = \frac{x_i x_j}{R^2}\bigl(\delta_{ij}+\mathcal{O}(r^{-\tau})\bigr) = 1 + \mathcal{O}(R^{-\tau}),
\end{equation*}
since $|x|=R$ on $\partial B_R$ and $g_{ij}=\delta_{ij}+\mathcal{O}(r^{-\tau})$; $\nu$ is asymptotically unit with respect to $g$.
\end{remark}
  \begin{definition}\label{ch16:defn:asymptotic-o-notation}
Let $(M^n, g)$ be an $n$-dimensional asymptotically flat manifold with radial coordinate $r = \sqrt{\sum_{i=1}^n x_i^2}$. Let $f, h$ be functions on $M^n$ with $h>0$ for sufficiently large $r$. The function $f$ satisfies
\begin{equation*}
f = \mathcal{O}(h(r))
\end{equation*}
if there exist constants $C>0$ and $R_0>0$ such that the uniform bound
\begin{equation*}
|f(p)| \leq C |h(r(p))|
\end{equation*}
holds for all $p\in M^n$ with $r(p)\geq R_0$.
\end{definition}
\begin{remark}\label{ch16:remark:o-equivalence-boundary}
Since $r(p)=R$ for all $p\in\partial B_R$, a function $f$ defined on $\partial B_R$ satisfies $f=\mathcal{O}(r^{-1})$ if and only if $f=\mathcal{O}(R^{-1})$, in the sense of Definition \ref{ch16:defn:asymptotic-o-notation}.
\end{remark}
\begin{definition}\label{ch16:defn:globally-smooth-distance}
Let $M^n$ be an asymptotically flat manifold. A smooth distance-like function is a nonnegative function $d_g\in C^\infty(M^n)$ for which $|\nabla_gd_g|$ is globally bounded. On the support of its plateau function, the outer truncation uses the explicit radial representative $d_g=r-2R_0$, extended smoothly over the compact core.
\end{definition}
\begin{remark}\label{ch16:remark:distance-comparability-scope}
If $d_g\ge0$ is smooth on an ambient neighborhood of a compact smooth hypersurface $S$ and vanishes on $S$, then $\nabla d_g=0$ on $S$. Signed distance provides the required linear lower bound for the tubular cutoffs.
\end{remark}
\begin{remark}\label{ch16:remark:distance-function-construction}
The fixed-core construction uses a radial plateau function and a Gaussian factor whose transition lies in a fixed compact annulus. The singular cutoffs use signed distance to each smooth hypersurface in a tubular neighborhood. Both constructions apply directly in their respective fixed regions.
\end{remark}
\begin{definition}\label{ch16:defn:exponential-truncation}
Set $R_1=2R_0$. Extend the exterior function $r-R_1$ to a smooth function $d_g\in C^\infty(M^n)$. Choose $\lambda\in C^\infty(M^n,[0,1])$ such that
\begin{equation*}
\lambda=0\quad(r\le \tfrac52R_0),\qquad
\lambda=1\quad(r\ge3R_0),
\end{equation*}
and $\lambda$ is smooth in the fixed compact annulus between these regions. For $\beta\ge1$, define
\begin{equation}\label{ch16:equation:exponential-truncation-global}
\varphi_\beta=1-\lambda\beta^{-1}\left(1-e^{-\beta d_g^2}\right).
\end{equation}
On $\operatorname{supp}\lambda$ one has $d_g=r-R_1\ge R_0/2$ and $r=d_g+2R_0$.
\end{definition}
\begin{remark}\label{ch16:remark:exponential-truncation-decay}
The function $\varphi_\beta$ is smooth, equals $1$ on $\{r\le \frac52R_0\}$, and tends to $1-\beta^{-1}$ as $r\to\infty$. Its gradient is
\begin{equation}\label{ch16:equation:gradient-truncation-with-plateau}
\nabla_g\varphi_\beta
=-2\lambda d_g e^{-\beta d_g^2}\nabla_gd_g
-\beta^{-1}\bigl(1-e^{-\beta d_g^2}\bigr)\nabla_g\lambda.
\end{equation}
The second term is supported in a fixed compact annulus and is $O(\beta^{-1})$ together with all its derivatives. On the support of the first term, we have the identity $d_g=r-2R_0$.
\end{remark}
\begin{definition}\label{ch16:defn:singularity-epsilon-neighborhood}
Let $\mathcal H\subset M^n$ be a compact closed two-sided smooth hypersurface, and let $\delta$ be the smooth background metric. On a sufficiently small tubular neighborhood $U_{\delta_0}$ there is a signed $\delta$-distance $s_{\mathcal H}$ with $s_{\mathcal H}=0$ and $|\nabla_\delta s_{\mathcal H}|_\delta=1$ on $\mathcal H$. For $0<\epsilon<\delta_0/2$, define
\begin{equation*}
\mathcal H_\epsilon=\{p\in U_{\delta_0}:|s_{\mathcal H}(p)|<\epsilon\}.
\end{equation*}
All singular layers below are taken with $\epsilon$ small enough that $\overline{\mathcal H_{2\epsilon}}\subset U_{\delta_0}$.
\end{definition}
\begin{definition}\label{ch16:defn:double-layer-exponential-truncation}
Let $\varphi_R$ be the truncation of Definition \ref{ch16:defn:exponential-truncation} with $\beta=R^3$, where the fixed compact core is enlarged to ensure $\mathcal H\subset\operatorname{int}K$. Define
\begin{equation}\label{ch16:equation:singular-cutoff-signed}
\chi_\epsilon(p)=
\begin{cases}
0, & |s_{\mathcal H}(p)|\le\epsilon,\\[2pt]
\theta\!\left(\dfrac{|s_{\mathcal H}(p)|-\epsilon}{\epsilon}\right), & \epsilon<|s_{\mathcal H}(p)|<2\epsilon,\\[4pt]
1, & p\notin\mathcal H_{2\epsilon},
\end{cases}
\end{equation}
and
\begin{equation*}
\psi_{\epsilon,R}=\varphi_R\chi_\epsilon.
\end{equation*}
Here $\theta\in C^\infty(\mathbb R)$ satisfies
\begin{equation}\label{ch16:equation:standard-smooth-cutoff}
\theta(t)=0\quad(t\le0),\qquad \theta(t)=1\quad(t\ge1),
\end{equation}
$\theta'>0$ on $(0,1)$, and all positive-order derivatives vanish at $0$ and $1$. Although $|s_{\mathcal H}|$ may be nonsmooth at $\mathcal H$, the function $\chi_\epsilon$ vanishes on a neighborhood of $\mathcal H$ and is globally smooth.
\end{definition}
\begin{remark}\label{ch16:remark:double-layer-separation}
On a fixed compact tubular neighborhood, the metrics $g$ and $\delta$ are uniformly equivalent and $|s_{\mathcal H}|$ is comparable to $\operatorname{dist}_g(\cdot,\mathcal H)$, with constants independent of $\epsilon$. Hence
\begin{equation*}
\operatorname{Vol}_g(\mathcal H_{2\epsilon})=O(\epsilon),\qquad
|\nabla_g\chi_\epsilon|_g\le C\epsilon^{-1}.
\end{equation*}
The support of $\nabla\chi_\epsilon$ lies in $\mathcal H_{2\epsilon}\setminus\overline{\mathcal H_\epsilon}$, while $\nabla\varphi_R$ vanishes on the fixed inner plateau containing that layer for all sufficiently small $\epsilon$.
\end{remark}
\begin{remark}\label{ch16:remark:cutoff-explicit}
One may take
\begin{equation*}
\theta(t)=
\begin{cases}
0, & t\le0,\\
\dfrac{\displaystyle\int_0^t e^{-\frac1{s(1-s)}}\,ds}{\displaystyle\int_0^1e^{-\frac1{s(1-s)}}\,ds}, &0<t<1,\\
1, &t\ge1.
\end{cases}
\end{equation*}
\end{remark}
\begin{definition}\label{ch16:defn:weighted-sobolev-space}
Let $(M^n,g)$ be an $n$-dimensional asymptotically flat manifold and let $\sigma \in C^\infty(M^n)$ be the weight function with $\sigma(x) = (1+r(x)^2)^{1/2}$ on $M^n \setminus K$ from item (vi) of Section \ref{ch16:subsection:notation-convention}. For any real number $\delta\in\mathbb{R}$, the weighted $L^2$ function space is defined by
\begin{equation*}
\begin{aligned}
L^2_{-\delta}(M^n)
={}&\Bigg\{ u\in L^2_{\text{loc}}(M^n) \,\Bigg|\,
\int_{M^n} |u|^2 \sigma^{-2\delta}\,dV_g < \infty \Bigg\}.
\end{aligned}
\end{equation*}
The weighted first-order Sobolev space is defined by
\begin{equation*}
H^1_{-\delta}(M^n) = \left\{ u\in L^2_{-\delta}(M^n) \,\bigg|\, \nabla_g u\in L^2_{-\delta+1}(M^n) \right\}.
\end{equation*}
The canonical norm on $H^1_{-\delta}$ is given by
\begin{equation*}
\|u\|_{H^1_{-\delta}}^2 = \|u\|_{L^2_{-\delta}}^2 + \|\nabla_g u\|_{L^2_{-\delta+1}}^2.
\end{equation*}
\end{definition}
\subsection{Energy Conditions: Mathematical Formulations}
For completeness, we record the energy conditions that motivate the Positive Mass Theorem and formulate the Ricci lower bounds used in our geometric statements.
\begin{definition}\label{ch16:defn:geometric-nonnegative-ricci}
A Riemannian manifold $(M^n, g)$ satisfies the \textbf{geometric nonnegative Ricci condition} provided that for every tangent vector $v\in T_pM^n$ at an arbitrary point $p\in M^n$, the Ricci quadratic form obeys
\begin{equation}\label{ch16:equation:geometric-nonnegative-ricci}
\text{Ric}_g(v, v) \geq 0.
\end{equation}
\end{definition}
\begin{definition}\label{ch16:defn:physical-strong-energy}
A four-dimensional Lorentzian manifold $(M^4, g)$ modeling physical spacetime satisfies the \textbf{strong energy condition} if for every timelike vector $v\in T_p M^4$ at any spacetime point $p$, the Ricci tensor satisfies
\begin{equation*}
\operatorname{Ric}_g(v, v) \geq 0.
\end{equation*}
The Einstein tensor entering the Einstein field equation is
\begin{equation*}
G(v, v) = \operatorname{Ric}_g(v, v) - \frac{1}{2} R_g \, g(v, v).
\end{equation*}
\end{definition}
\begin{remark}\label{ch16:remark:sec-physical-motivation}
The Riemannian theorems are formulated using $\operatorname{Ric}_g \geq 0$ or $R_g \geq 0$.
\end{remark}
\begin{definition}\label{ch16:defn:ricci-lower-decay-bound}
A Riemannian manifold $(M^n, g)$ satisfies the \textbf{quadratic Ricci lower decay bound} if there exists a positive constant $k>0$ such that the Ricci quadratic form satisfies
\begin{equation}\label{ch16:equation:weak-energy-ricci-bound}
\text{Ric}_g(v, v) \geq -\frac{k}{\sigma(p)^2} |v|_g^2
\end{equation}
for all tangent vectors $v\in T_p M^n$ and all points $p\in M^n$. Here $\sigma\in C^\infty(M^n)$ is the weight from item (vi) of Section \ref{ch16:subsection:notation-convention}, satisfying $\sigma\geq1$ and $\sigma=(1+r^2)^{1/2}$ on the end. The expression $|v|_g^2=g_{ij}v^iv^j$ denotes the squared Riemannian norm of $v$.
\end{definition}
\begin{remark}\label{ch16:remark:ricci-decay-note}
If $\operatorname{Ric}_g \geq 0$, then \eqref{ch16:equation:weak-energy-ricci-bound} holds for every $k>0$, since the right-hand side is non-positive. The Ricci curvature bounds \eqref{ch16:equation:geometric-nonnegative-ricci} and \eqref{ch16:equation:weak-energy-ricci-bound} are geometric conditions on the metric; their relation to metric decay rates is discussed in \cite{ch15:Bartnik1986}.
\end{remark}
Weighted solvability is the analytic input for the harmonic-correction construction.

The weighted solvability of the scalar-curvature equation on asymptotically flat manifolds is also treated by Cantor--Brill \cite{ch16:BrillCantor1981}.
We use the following form of Lemma 2.26 of the first paper.
\begin{lemma}\label{ch16:lemma:weighted-poisson-solvability}
Let $n\geq 3$ and let $(M^n,g)$ be an $n$-dimensional asymptotically flat manifold. Assume that the weight parameter satisfies
\begin{equation}\label{ch16:equation:weighted-poisson-delta-range}
\delta\in\left(2-\frac{n}{2},\ \frac{n}{2}\right).
\end{equation}
Equivalently, the shifted weight $\delta_B:= \delta-\frac{n}{2}$ lies in $(2-n,0)$: by \cite{ch15:Bartnik1986} the exceptional weights of the Laplace--Beltrami operator form the integer set $\mathbb{Z}\setminus(2-n,0)$, and there are no exceptional weights within the interval $(2-n,0)$. Then the Laplace--Beltrami operator
\begin{equation}\label{ch16:equation:weighted-poisson-isomorphism}
\Delta_g: W^{2,2}_{-\delta}(M^n) \longrightarrow L^2_{-\delta+2}(M^n)
\end{equation}
is an isomorphism. Consequently, for any $f\in L^2_{-\delta+2}(M^n)$ there exists a unique $v\in W^{2,2}_{-\delta}(M^n)$ satisfying the strong-form equation
\begin{equation*}
\Delta_g v = -f \quad \text{on } M^n,
\end{equation*}
and the uniform estimate
\begin{equation}\label{ch16:equation:weighted-energy-estimate}
\|v\|_{W^{2,2}_{-\delta}} \leq C \|f\|_{L^2_{-\delta+2}}
\end{equation}
holds for some constant $C>0$ depending only on the dimension $n$, the metric asymptotic decay rate, the geometry of the compact core, and the parameter $\delta$.
\end{lemma}
\subsection{Exponential Cutoff Functions}
\label{ch16:section:technical-lemmas}
The analytic construction addresses convergence at infinity, asymptotic control of harmonic functions, and regularization near compact closed hypersurface singularities.
\subsubsection{Construction of Radial Plateaus and Singular Cutoffs}
\label{ch16:subsection:global-smooth-distance-construct}
The outer and inner truncations require different distance functions. A radial plateau is sufficient at infinity, whereas a signed tubular distance resolves a compact singular hypersurface. Their constructions and uniform derivative bounds are arranged below in the order used by the cutoff calculus.
We use the following form of Lemma 3.5 of the first paper.
\begin{lemma}\label{ch16:lemma:core-distance-coordinate-radius}
The functions $d_g$ and $\lambda$ in Definition \ref{ch16:defn:exponential-truncation} can be chosen with the following properties: $d_g,\lambda\in C^\infty(M^n)$; $\lambda=0$ on $\{r\le\frac52R_0\}$; $\lambda=1$ on $\{r\ge3R_0\}$; and on $\operatorname{supp}\lambda$:
\begin{equation}\label{ch16:equation:core-distance-exact}
d_g=r-2R_0,\qquad r=d_g+2R_0,\qquad d_g\ge\tfrac12R_0.
\end{equation}
Moreover $|\nabla_gd_g|$ and $|\Delta_gd_g|$ are bounded on $\operatorname{supp}\lambda$, and
\begin{equation*}
\Delta_gd_g=\frac{n-1}{r}+O(r^{-\tau-1})
\end{equation*}
on the asymptotic end.
\end{lemma}
We use the following form of Proposition 3.6 of the first paper.
\begin{proposition}\label{ch16:proposition:global-smooth-distance-gradient-bounded}
There is a constant $C>0$ such that
\begin{equation*}
|\nabla_gd_g|\le C\quad\text{on }\operatorname{supp}\lambda,
\qquad |\nabla_g\lambda|\le C,\qquad |\Delta_g\lambda|\le C
\end{equation*}
uniformly on $M^n$.
\end{proposition}
\subsubsection{Properties of Exponential Cutoff Function}
\label{ch16:subsection:truncation-function-properties}
Once the radial function is fixed, the Gaussian width determines every error rate. The gradient and gradient-energy estimates below quantify this dependence and turn the formal cutoff into a test function whose truncation error can be estimated uniformly on the end.
We use the following form of Lemma 3.7 of the first paper.
\begin{lemma}\label{ch16:lemma:truncation-gradient-integral}
Let $\varphi_\beta$ be as in Definition \ref{ch16:defn:exponential-truncation}. Then $\varphi_\beta$ is smooth and equals $1$ on the fixed inner plateau. Moreover, there is $C>0$ independent of $\beta\ge1$ such that
\begin{equation}\label{ch16:equation:gradient-distance-bound}
|\nabla_gd_g|\le C\quad\text{on }\operatorname{supp}\lambda,
\end{equation}
\begin{equation}\label{ch16:equation:gradient-truncation-bound}
|\nabla_g\varphi_\beta|\le C\beta^{-1/2},
\end{equation}
and
\begin{equation}\label{ch16:equation:truncation-gradient-integral}
\int_{M^n}|\nabla_g\varphi_\beta|^2\,dV_g\le C\beta^{-3/2}.
\end{equation}
In particular, for $\varphi_R=\varphi_{R^3}$:
\begin{equation}\label{ch16:equation:truncation-integral-beta-r3}
\int_{M^n}|\nabla_g\varphi_R|^2\,dV_g\le CR^{-9/2}.
\end{equation}
For $n=3$ the general bound is also $\int_M|\nabla\varphi_\beta|^2\,dV_g\le C\beta^{-n/2}$.
\end{lemma}
\subsubsection{Separated Multi-Layer Cutoffs}
For finitely many disjoint singular hypersurfaces, the cutoff is constructed componentwise and then combined by multiplication.
We use the following form of Proposition 3.13 of the first paper.
\begin{proposition}\label{ch16:proposition:multiple-singularity-global-distance}
Let $\mathcal H_1,\dots,\mathcal H_k$ be mutually disjoint compact closed two-sided smooth hypersurfaces in $M^n$. There are $\epsilon_0>0$ and smooth functions $\chi_{\epsilon,i}$, for $0<\epsilon<\epsilon_0$, such that their transition layers are pairwise disjoint and
\begin{equation*}
\operatorname{Vol}_g((\mathcal H_i)_{2\epsilon})\le C\epsilon,
\qquad |\nabla_g\chi_{\epsilon,i}|\le C\epsilon^{-1},
\qquad 0\le\chi_{\epsilon,i}\le1.
\end{equation*}
The product
\begin{equation*}
\Psi_{\epsilon,R}=\varphi_R\prod_{i=1}^k\chi_{\epsilon,i}
\end{equation*}
is smooth, vanishes on a neighborhood of each $\mathcal H_i$, and equals $\varphi_R$ outside the union of the layers $(\mathcal H_i)_{2\epsilon}$.
\end{proposition}

\section{Harmonic Coordinates and ADM Mass}
\label{ch16:section:nonnegativity-proof}
The Bochner formula allows us to express the ADM mass through boundary integrals of harmonic-function gradients. In deriving this representation, we use the truncations and harmonic sequences from Section \ref{ch16:section:technical-lemmas}; the curvature sign convention $\operatorname{Ric}_{jk}=R^{i}{}_{jik}$ of Subsection \ref{ch16:subsection:notation-convention} (vii) remains in force.

\subsection{The Bochner Identity and Mass Variation}\label{ch16:subsection:fundamental-bochner-identity-mass-variation}
The Bochner formula converts second derivatives of harmonic functions into Hessian and Ricci terms, while local elliptic compactness identifies the limit of a bounded correction sequence. Before passing to boundary fluxes, we recall these two inputs separately.
We use the following form of Lemma 4.1 of the first paper.
\begin{lemma}\label{ch16:lemma:bochner-formula}
Let $(M^n, g)$ be an $n$-dimensional Riemannian manifold, and let $u \in C^\infty(M^n)$ be a smooth function. Then:
\begin{equation}\label{ch16:equation:display-formula-1739}
\begin{aligned}
\frac{1}{2} \Delta_g |\nabla_g u|^2 = {}& |\nabla_g^2 u|^2 + \text{Ric}_g(\nabla_g u, \nabla_g u) \\
&+ \langle \nabla_g u, \nabla_g (\Delta_g u) \rangle,
\end{aligned}
\end{equation}
where $\nabla_g^2 u = \nabla_i \nabla_j u$ is the Hessian tensor, with the norm
\begin{equation*}
|\nabla_g^2 u|^2 = g^{ik}g^{jl} \nabla_i \nabla_j u \cdot \nabla_k \nabla_l u,
\end{equation*}
and $\text{Ric}_g(\nabla_g u, \nabla_g u) = g^{ik}g^{jl} \text{Ric}_{ij} \nabla_k u \cdot \nabla_l u$ denotes the Ricci quadratic form evaluated on $\nabla_g u$, where $\text{Ric}_{ij}$ denotes the Ricci tensor components.
\end{lemma}
We use the following form of Lemma 4.2 of the first paper.
\begin{lemma}\label{ch16:lemma:weight-sobolev-embed}
Let $(M^n,g)$ be asymptotically flat and let $\{v_j\}\subset H^1_{-\delta}(M^n)$ be bounded. Suppose that, on the exterior domain $E=M^n\setminus\overline{B_{R_0}}$, each $v_j$ solves $\Delta_gv_j=f_j$, where $\{f_j\}$ is bounded in $C^{k,\alpha}(K)$ for every compact $K\subset E$ and every fixed $k$ used below. Then a subsequence converges in $C^{2,\alpha}_{\mathrm{loc}}(E)$. If the original sequence also converges weakly in $H^1_{-\delta}$, the local limit equals that weak limit.
\end{lemma}
 \subsection{Construction of Modified Harmonic Function Sequences}
\label{ch16:subsection:modified-harmonic-sequence}
The next construction solves the harmonic correction problem with a controlled source at infinity. The weighted isomorphism and uniform source estimate provide the correction in the energy class.
We use the following form of Proposition 4.3 of the first paper.
\begin{proposition}\label{ch16:proposition:modified-harmonic-existence}
Let $(M^n, g)$ be an $n$-dimensional asymptotically flat manifold in the sense of Definition \ref{ch16:defn:asymptotically-flat-manifold}; the decay exponent lies in the full Bartnik range $\tau > \frac{n-2}{2}$. The construction distinguishes two cases according to the position of $\tau$ relative to $1$.

\medskip
For $\tau>1$, we use the weighted isomorphism. Fix any weight parameter $\delta$ satisfying
\begin{equation}\label{ch16:equation:weight-delta-def}
\delta\in\left(\max\left\{2-\frac{n}{2},\ \frac{n+2}{2}-\tau\right\},\ \frac{n}{2}\right).
\end{equation}
Let $\varphi_R$ denote the exponential cutoff with $\beta = R^3$. For $R>1$, put $a_R=1-R^{-3}$. For each $i \in \{1,\dots,n\}$, there exists $v_{i,R} \in H^1_{-\delta}(M^n)$ such that
\begin{equation*}
u_{i,R} = a_R^{-1}x_i \varphi_R + v_{i,R}
\end{equation*}
satisfies $\Delta_g u_{i,R} = 0$. Moreover, there exists a constant $C = C(n,g,\tau,\delta) > 0$, independent of $R$ for $R\geq2$, such that the uniform energy estimate
\begin{equation*}
\|v_{i,R}\|_{H^1_{-\delta}(M^n)} \leq C
\end{equation*}
holds.

\medskip
For $\frac{n-2}{2}<\tau\le1$, we use the nonexceptional weighted construction. This case occurs only for $n=3$. For every $\tau'\in(\frac{n-2}{2},\tau)$ and each $i\in\{1,\dots,n\}$, there exists $u_i\in C^\infty(M^n)$ such that $\Delta_gu_i=0$ and
\begin{equation}\label{ch16:equation:harmonic-decomp-barrier}
u_i=x_i+w_i,\qquad
w_i=O(r^{1-\tau'}),\qquad
\nabla_gw_i=O(r^{-\tau'}),\qquad
\nabla_g^2w_i=O(r^{-\tau'-1}).
\end{equation}
At the endpoint $\tau=1$, this says that for every $\epsilon\in(0,1-\frac{n-2}{2})$:
\begin{equation}\label{ch16:equation:harmonic-decomp-barrier-endpoint}
u_i=x_i+w_i,\qquad w_i=O(r^\epsilon),\qquad
\nabla_gw_i=O(r^{-1+\epsilon}),\qquad
\nabla_g^2w_i=O(r^{-2+\epsilon}).
\end{equation}
\end{proposition}

\begin{remark}\label{ch16:remark:weighted-harmonic-construction}
The weight parameter fixed in \eqref{ch16:equation:weight-delta-def} satisfies $\delta\in(2-\frac{n}{2},\frac{n}{2})$. The shifted weight $\delta_B=\delta-\frac{n}{2}$ lies in $(2-n,0)$, which contains no exceptional weights. On every fixed compact subset, the weighted norms are equivalent to their unweighted counterparts, and Rellich compactness applies after restriction. The constraint $\delta>\frac{n+2}{2}-\tau$ in the choice of $\delta$ ensures that the unscaled source term $f_{i,R} = \mathcal{O}(r^{-\tau-1})$ belongs to $L^2_{-\delta+2}(M^n)$, since the controlling radial integral $\int^{\infty} r^{\,n+1-2\delta-2\tau}\,dr$ converges precisely under the condition $\tau>\frac{n+2}{2}-\delta$; since the interval $(2-n,0)$ contains no exceptional weights for $\Delta_g$, Bartnik's isomorphism result \cite[Proposition 2.2]{ch15:Bartnik1986}, as formulated in Lemma \ref{ch16:lemma:weighted-poisson-solvability}, yields unique solvability of the Poisson equation in the weighted Sobolev spaces.
\end{remark}
\subsection{Global Convergence of Harmonic Function Sequences}
\label{ch16:subsection:harmonic-sequence-convergence}
Global harmonic limits are obtained from the modified functions of Subsection \ref{ch16:subsection:modified-harmonic-sequence}. The following expansion keeps the dipole scale and the low-decay endpoint under one convention: $u_i=x_i+w_i$ with $w_i=o(r^{1-\min(\tau,n-1)+\epsilon})$ for every $\epsilon>0$.
We use the following form of Lemma 4.8 of the first paper.
\begin{lemma}\label{ch16:lemma:harmonic-asymptotic-expansion}
Let $(M^n,g)$ with $n\geq3$ be an asymptotically flat manifold in the sense of Definition \ref{ch16:defn:asymptotically-flat-manifold}.
Let $u_i\in C^\infty(M^n)$ be the global harmonic functions supplied directly by Proposition \ref{ch16:proposition:modified-harmonic-existence} in Case 2, or obtained from its modified harmonic family in Case 1 by the subsequential compactness of Lemma \ref{ch16:lemma:weight-sobolev-embed}.
Decompose each harmonic coordinate function as $u_i = x_i + w_i$. Then for every $\epsilon>0$ the perturbation term satisfies the Bartnik-type decay estimates with $\epsilon$-loss
\begin{equation}\label{ch16:equation:harmonic-decomp-u}
\begin{aligned}
w_i &= o\!\left(r^{1-\min(\tau,n-1)+\epsilon}\right),\\
\nabla_g w_i &= \mathcal{O}\!\left(r^{-\min(\tau,n-1)+\epsilon}\right),\\
\nabla_g^2 w_i &= \mathcal{O}\!\left(r^{-\min(\tau,n-1)-1+\epsilon}\right)
\end{aligned}
\end{equation}
as $r\to\infty$ on $M^n\setminus\overline{B_{R_0}}$, throughout the full Bartnik range $\tau>\frac{n-2}{2}$ used in the mass theorems.
Furthermore, for every $\epsilon>0$ the Riemannian gradient satisfies
\begin{equation}\label{ch16:equation:grad-u-asymp}
\nabla_g u_i = e_i + \mathcal{O}(r^{\epsilon-\min(\tau,n-1)}).
\end{equation}
In the asymptotic coordinate chart, the metric and its inverse satisfy the expansions
\begin{equation}\label{ch16:equation:metric-asymp-g}
g_{ij}=\delta_{ij}+\mathcal{O}(r^{-\tau}),\quad g^{ij}=\delta^{ij}+\mathcal{O}(r^{-\tau}).
\end{equation}
\end{lemma}
\begin{remark}\label{ch16:remark:tau-prime-convention}
The finite-dimensional theory of polynomial-growth harmonic functions on complete manifolds is developed in \cite{ch16:Colding1997}. The existence and asymptotic expansions used here follow from Bartnik's weighted elliptic theory \cite{ch15:Bartnik1986}. More specifically, existence is supplied by Proposition 4.3 of the first paper, while the end expansion is Lemma 4.8 of the first paper. The cap at the exponent $n-1$ corresponds to the dipole scale $w=\mathcal O(r^{2-n})$ when $\tau>n-1$. The main theorems use the estimates at exponents $\tau'\in\bigl(\frac{n-2}{2},\min(\tau,n-1)\bigr)$.
The strict exponent $\tau'<\min(\tau,n-1)$ has two sources. In Case 1, when $\tau<n-1$, the source condition places $\delta$ strictly above $\frac{n+2}{2}-\tau$; when $\tau\ge n-1$, the shifted weight is free in $(2-n,0)$ and the dipole scale is approached from above. In Case 2 the source inclusion requires $\tau'<\tau$, since the radial integral contains $\int^\infty r^{p(\tau'-\tau)-1}\,dr$. Consequently, Lemma \ref{ch16:lemma:harmonic-asymptotic-expansion} is stated for every $\epsilon>0$. At $\tau=1$, the choice $\tau'=1-\epsilon$ implies \eqref{ch16:equation:harmonic-decomp-barrier-endpoint}.
\end{remark}
The gradient expansion makes the map $(u_1,\dots,u_n)$ a diffeomorphism outside a large compact set. The exterior harmonic chart supplies the exact harmonicity identity used as the gauge in which the sharp mass remainder becomes quadratic.
We use the following form of Lemma 4.10 of the first paper.
\begin{lemma}\label{ch16:lemma:harmonic-coordinate-chart}
Let $(M^n,g)$ with $n\ge3$ be an asymptotically flat manifold in the sense of Definition \ref{ch16:defn:asymptotically-flat-manifold}, with decay exponent $\tau>\frac{n-2}{2}$, and let $\{u_i\}_{i=1}^n$ be the global harmonic functions from Lemma \ref{ch16:lemma:harmonic-asymptotic-expansion}. Then there exist radii $R_1\ge R_0$ and $R'>0$, an open connected subset $D\subset M^n\setminus B_{R_1}$, and an exterior region $V=\mathbb R^n\setminus\overline{B_{R'}}$ such that
\begin{equation*}
u=(u_1,\dots,u_n)\colon D\longrightarrow V
\end{equation*}
is a diffeomorphism. Thus $u$ defines a harmonic coordinate chart on the exterior region $D$. The complement $M\setminus D$ is compact. We denote the coordinate balls of this chart by
\begin{equation*}
B'_R:= \bigl\{p\in D:\ |u(p)|<R\bigr\}\cup (M\setminus D),\qquad \partial B'_R=\{|u|=R\}
\end{equation*}
for $R>R'$.
In the $u$-coordinates the metric takes the form $g'=\delta+h'$ with
\begin{equation}\label{ch16:equation:metric-in-u-coords}
h'_{jl}=\mathcal{O}\!\left(r^{-\min(\tau,n-1)+\epsilon}\right),\qquad
\partial_k h'_{jl}=\mathcal{O}\!\left(r^{-\min(\tau,n-1)-1+\epsilon}\right)
\end{equation}
for every $\epsilon>0$, and the harmonic coordinate condition holds exactly:
\begin{equation}\label{ch16:equation:harmonic-coordinate-condition}
\partial_j\bigl(\sqrt{g'}\,g'^{\,jl}\bigr)=0,\qquad l=1,\dots,n.
\end{equation}
\end{lemma}
Inside the harmonic gauge, the ADM integrand can be compared directly with the normal derivative of $\sum_i|\nabla u_i|^2$. The sharp flux comparison and the simplified harmonic Bochner asymptotics are stated successively because their error exponents are used jointly in the global mass identity.
We use the following form of Lemma 4.11 of the first paper.
\begin{lemma}\label{ch16:lemma:sharp-mass-identity}
Let $(M^n,g)$ with $n\ge3$ be an asymptotically flat manifold in the sense of Definition \ref{ch16:defn:asymptotically-flat-manifold}, with decay exponent $\tau>\frac{n-2}{2}$ (recall that Definition \ref{ch16:defn:asymptotically-flat-manifold} includes $R_g\in L^1(M^n)$), and let $\{u_i\}_{i=1}^n$ and $B'_R$ be as in Lemma \ref{ch16:lemma:harmonic-coordinate-chart}. Then
\begin{equation}\label{ch16:equation:sharp-mass-identity}
\admfactor\,m_{\mathrm{ADM}} = \lim_{R\to\infty}\ \frac12\int_{\partial B'_R}\partial_\nu\Bigl(\sum_{i=1}^n|\nabla_g u_i|^2\Bigr)\,dA,
\end{equation}
where $\partial_\nu$ denotes the outward $g$-unit normal derivative of $\partial B'_R$. More precisely, let
\begin{equation}\label{ch16:equation:u-adm-flux}
F(R):=\int_{\partial B'_R}A'_l\,\nu^l\,dA,\qquad A'_l:=\sum_{j=1}^n\partial_j g'_{jl}-\partial_l\operatorname{tr}g',
\end{equation}
denote the ADM flux at radius $R$ computed in the $u$-coordinates. Then the two sides of \eqref{ch16:equation:sharp-mass-identity} compare with $F(R)$ at radius $R$ as
\begin{equation}\label{ch16:equation:flux-sharp-comparison}
\frac12\int_{\partial B'_R}\partial_\nu\Bigl(\sum_{i=1}^n|\nabla_g u_i|^2\Bigr)\,dA = F(R) + \mathcal{O}\bigl(R^{\,n-2\min(\tau,n-1)-2+2\epsilon}\bigr)
\end{equation}
for regular values $R$ of $|u|^2$ and every $\epsilon>0$. If $\epsilon<\min(\tau,n-1)-\frac{n-2}{2}$, then the remainder tends to zero, and Lemma \ref{ch16:lemma:adm-chart-invariance} implies $F(R)\to\admfactor\,m_{\mathrm{ADM}}$ as $R\to\infty$.
\end{lemma}
\begin{remark}
Regular values are dense by Sard's theorem. Such an $\epsilon$ exists because $\min(\tau,n-1)>(n-2)/2$; the $\tau'$-convention of Remark \ref{ch16:remark:tau-prime-convention} leaves this condition unchanged.
\end{remark}
We use the following form of Lemma 4.12 of the first paper.
\begin{lemma}\label{ch16:lemma:bochner-harmonic-simplified}
Let $(M^n, g)$ with $n\geq3$ be an asymptotically flat manifold in the sense of Definition \ref{ch16:defn:asymptotically-flat-manifold}, and suppose $u\in C^\infty(M^n)$ satisfies the harmonic equation $\Delta_g u = 0$. Then the Bochner identity
\begin{equation}\label{ch16:equation:bochner-harmonic-simplified-final}
\frac{1}{2}\Delta_g |\nabla_g u|^2 = |\nabla_g^2 u|^2 + \operatorname{Ric}_g(\nabla_g u,\nabla_g u)
\end{equation}
holds globally on $M^n$. If $u=u_\alpha$ is one of the coordinate functions of Lemma \ref{ch16:lemma:harmonic-asymptotic-expansion}, then the following asymptotic decay relations hold as $r\to\infty$ on $M^n\setminus\overline{B_{R_0}}$:
\begin{equation}\label{ch16:equation:grad-vector-exp}
\nabla_g u = e_\alpha + \mathcal{O}\!\left(r^{-\min(\tau,n-1)+\epsilon}\right)
\end{equation}
\begin{equation*}
|\nabla_g u|^2 = 1 + \mathcal{O}\!\left(r^{-\min(\tau,n-1)+\epsilon}\right)
\end{equation*}
\begin{equation}\label{ch16:equation:harmonic-grad-grad-squared-decay}
\big|\nabla_g |\nabla_g u|^2\big| = \mathcal{O}\!\left(r^{-\min(\tau,n-1)-1+\epsilon}\right)
\end{equation}
where $\tau > \frac{n-2}{2}$ denotes the decay exponent of asymptotically flat manifolds, and each asymptotic relation holds for every $\epsilon>0$ by Lemma \ref{ch16:lemma:harmonic-asymptotic-expansion}.
\end{lemma}
\begin{remark}\label{ch16:remark:bochner-harmonic}
The cross term in \eqref{ch16:equation:bochner-harmonic-simplified-final} vanishes pointwise by the harmonic property of $u$. All asymptotic exponents in \eqref{ch16:equation:grad-vector-exp}--\eqref{ch16:equation:harmonic-grad-grad-squared-decay} are stated in the sense of Lemma \ref{ch16:lemma:harmonic-asymptotic-expansion}, and the Hessian estimate $\nabla_g^2u=O(r^{-\min(\tau,n-1)-1+\epsilon})$ includes the Christoffel-symbol contribution of the coordinate part.
\end{remark}
\subsection{The Sharp Harmonic-Gauge Mass Formula}
\label{ch16:subsection:mass-functional-variational}
The harmonic-coordinate formula of Lemma \ref{ch16:lemma:sharp-mass-identity} is the mass representation used in the Bochner and Penrose arguments below.
\begin{remark}\label{ch16:remark:adm-equivalence-range}
Lemma \ref{ch16:lemma:sharp-mass-identity} holds throughout the Bartnik range $\tau>\frac{n-2}{2}$, with $R_g\in L^1(M^n)$ included in Definition \ref{ch16:defn:asymptotically-flat-manifold} \cite{ch15:Bartnik1986}. By \eqref{ch16:equation:flux-sharp-comparison}, the harmonic-gradient flux differs from the $u$-coordinate ADM flux $F(R)$ of \eqref{ch16:equation:u-adm-flux} by $\mathcal{O}\bigl(R^{\,n-2\min(\tau,n-1)-2+2\epsilon}\bigr)$. This remainder tends to zero for $\epsilon<\min(\tau,n-1)-\frac{n-2}{2}$, while $F(R)\to\admfactor\,m_{\mathrm{ADM}}$ by Lemma \ref{ch16:lemma:adm-chart-invariance}. The exact harmonic coordinate condition \eqref{ch16:equation:harmonic-coordinate-condition} is essential: in the $u$-coordinates the ADM integrand coincides with $-\frac12\partial_l\operatorname{tr}h'$ up to a quadratic error $\mathcal{O}(r^{-2\min(\tau,n-1)-1+2\epsilon})$, and $-\frac12\partial_\nu\operatorname{tr}h'$ is precisely half the normal derivative of $\sum_i|\nabla_g u_i|^2$. This identifies the mass and gives the sharp remainder stated in Lemma \ref{ch16:lemma:sharp-mass-identity}.
\end{remark}
\subsection{The Unified Mass--Bochner Identity}
\label{ch16:section:proof-adm-nonnegativity}
The mass--Bochner identity holds for arbitrary curvature and provides the global Hessian--curvature representation used in the multiscale and singular-limit arguments below.

\subsubsection{A Unified Mass--Bochner Identity}
\label{ch16:subsection:master-mass-identity}

The sharp flux and trace expansion are now assembled into the master mass formula. The cutoff cross term is estimated explicitly because the same identity enters the singular analysis.

Let $(M^n, g)$ be an $n$-dimensional asymptotically flat manifold with $n\geq3$ in the sense of Definition \ref{ch16:defn:asymptotically-flat-manifold}, with decay exponent $\tau>\frac{n-2}{2}$. The trace and flux identities below require no curvature sign condition.
Let $u_i\in C^\infty(M^n)$ be the global harmonic functions of Lemma \ref{ch16:lemma:harmonic-asymptotic-expansion}. By Lemma \ref{ch16:lemma:harmonic-asymptotic-expansion}, these harmonic functions satisfy the decomposition and asymptotic estimates
\begin{equation}\label{ch16:equation:harmonic-scalar-final}
\begin{aligned}
u_i &= x_i + w_i,\qquad \Delta_g u_i = 0,\\
w_i &= \mathcal{O}\!\left(r^{1-\min(\tau,n-1)+\epsilon}\right),\\
\nabla_g u_i &= e_i + \mathcal{O}\!\left(r^{-\min(\tau,n-1)+\epsilon}\right)
\end{aligned}
\end{equation}
as $r\to\infty$ for every $\epsilon>0$, where $\{e_i\}_{i=1}^n$ denotes the standard Euclidean orthonormal frame of the asymptotic chart and $\tau>\frac{n-2}{2}$ is the decay exponent of Definition \ref{ch16:defn:asymptotically-flat-manifold}.
Summing the Bochner formula of Lemma \ref{ch16:lemma:bochner-formula} over $i=1,\dots,n$ yields
\begin{equation}\label{ch16:equation:bochner-scalar-final}
\frac{1}{2}\Delta_g \sum_{i=1}^n |\nabla_g u_i|^2 = \sum_{i=1}^n |\nabla_g^2 u_i|^2 + \sum_{i=1}^n \operatorname{Ric}_g(\nabla_g u_i, \nabla_g u_i).
\end{equation}
We put $s=\min(\tau,n-1)$ and write $E_i=\nabla_g u_i-e_i$. In the asymptotic chart, the exact decomposition
\begin{equation*}
E_i=(g^{k\ell}-\delta^{k\ell})\delta_{\ell i}\,\partial_k+g^{k\ell}(\partial_\ell w_i)\,\partial_k
\end{equation*}
and Lemma \ref{ch16:lemma:harmonic-asymptotic-expansion} imply $E_i=\mathcal{O}(r^{-s+\epsilon})$, with the understanding of Remark \ref{ch16:remark:tau-prime-convention}. Expanding the summed Ricci quadratic form in this error term establishes the following decomposition. For each index $i$:
\begin{equation}\label{ch16:equation:ricci-sum-expansion-scalar}
\operatorname{Ric}_g(\nabla_g u_i, \nabla_g u_i) = \operatorname{Ric}_g(e_i, e_i) + 2\operatorname{Ric}_g(e_i, E_i) + \operatorname{Ric}_g(E_i, E_i).
\end{equation}
The frame $\{e_i\}$ is Euclidean orthonormal, not $g$-orthonormal. Consequently, the trace identity
\begin{equation*}
\sum_{i=1}^n\operatorname{Ric}_g(e_i,e_i)=R_g
\end{equation*}
does not apply. The remainder is defined directly by
\begin{equation}\label{ch16:equation:ric-trace-scalar-final}
\Theta:= \sum_{i=1}^n \operatorname{Ric}_g(\nabla_g u_i, \nabla_g u_i) - R_g,
\end{equation}
such that $\sum_{i=1}^n \operatorname{Ric}_g(\nabla_g u_i, \nabla_g u_i) = R_g + \Theta$ holds by definition. Writing $R_g=g^{ij}\operatorname{Ric}_{ij}$ and summing \eqref{ch16:equation:ricci-sum-expansion-scalar}, we obtain
\begin{equation*}
\begin{aligned}
\Theta={}&\sum_{i,j=1}^n(\delta^{ij}-g^{ij})\operatorname{Ric}_{ij}
+2\sum_{i=1}^n\operatorname{Ric}_g(e_i,E_i)\\
&\quad+\sum_{i=1}^n\operatorname{Ric}_g(E_i,E_i).
\end{aligned}
\end{equation*}
We then combine the decay estimate $|\operatorname{Ric}_g|=\mathcal{O}(r^{-\tau-2})$ with the inverse-metric bound $g^{ij}-\delta^{ij}=\mathcal{O}(r^{-\tau})$ and the harmonic-correction bound $|\nabla_g w_i|=\mathcal{O}(r^{-s+\epsilon})$. These estimates show that the three groups of terms admit the bounds
\begin{equation*}
\begin{aligned}
\sum_{i,j=1}^n(\delta^{ij}-g^{ij})\operatorname{Ric}_{ij}
&=\mathcal{O}(r^{-2\tau-2}),\\
2\sum_{i=1}^n\operatorname{Ric}_g(e_i,E_i)
&=\mathcal{O}(r^{-2\tau-2})+\mathcal{O}(r^{-\tau-s-2+\epsilon}),\\
\sum_{i=1}^n\operatorname{Ric}_g(E_i,E_i)
&=\mathcal{O}(r^{-\tau-2s-2+2\epsilon}).
\end{aligned}
\end{equation*}
Here the inverse-metric part of $E_i$ is included in the first bound on the linear terms. Because $\tau\geq s$ and $\epsilon$ may be chosen smaller than $s$, these estimates establish the unified envelope
\begin{equation}\label{ch16:equation:remainder-decay-scalar}
\Theta = \mathcal{O}\bigl(r^{-\tau-\min(\tau,n-1)-2+\epsilon}\bigr)
\end{equation}
as $r \to \infty$, with $\tau > \frac{n-2}{2}$ from the definition of asymptotically flat manifolds; the order is understood at any $\tau'\in\bigl(\frac{n-2}{2},\min(\tau,n-1)\bigr)$ per Remark \ref{ch16:remark:tau-prime-convention}.
The remainder is integrable. Indeed, \eqref{ch16:equation:remainder-decay-scalar} and the volume element estimate on the asymptotic end yield
\begin{equation}\label{ch16:equation:theta-integrability-check}
\int_{M^n}|\Theta|\,dV_g\leq C+C\int_{R_0}^{\infty}r^{\,n-3-\tau-\min(\tau,n-1)+\epsilon}\,dr,
\end{equation}
where the first constant absorbs the compact-core contribution. The integral converges whenever $\epsilon<\tau+\min(\tau,n-1)-(n-2)$. Since $0\leq\varphi_R\leq1$ and $\varphi_R\to1$ pointwise, dominated convergence also yields
\begin{equation}\label{ch16:equation:theta-term-dct-limit}
\lim_{R\to\infty}\int_{M^n}\varphi_R^2\Theta\,dV_g=\int_{M^n}\Theta\,dV_g.
\end{equation}

\begin{proposition}\label{ch16:remark:truncation-role}
For the exponential cutoff $\varphi_R$ with $\beta=R^{3}$ and for each global harmonic coordinate function $u=u_i$ of Lemma \ref{ch16:lemma:harmonic-asymptotic-expansion}, the following cutoff limit holds.
Consequently, the cutoff cross term satisfies
\begin{equation*}
\lim_{R\to\infty}\int_{B_R}\varphi_R\big\langle\nabla_g\varphi_R,\nabla_g|\nabla_g u_i|^2\big\rangle dV_g = 0.
\end{equation*}
\end{proposition}

\begin{proof}
The exact identity \eqref{ch16:equation:sharp-mass-identity} identifies the boundary flux directly. The exponential cutoff $\varphi_R$ with $\beta=R^3$ is also used in the construction of Proposition \ref{ch16:proposition:modified-harmonic-existence} (Case 1). We put $s=\min(\tau,n-1)$ for the remainder of this remark. Its boundary behavior follows from Lemma \ref{ch16:lemma:core-distance-coordinate-radius}: on $\partial B_R$ one has $\lambda=1$ and $d_g=r-2R_0\ge cR$ for large $R$, and hence $R^3d_g^2\ge c^2R^5$ and
\begin{equation}\label{ch16:equation:truncation-boundary-asymp}
\varphi_R\big|_{\partial B_R}=1-R^{-3}+\mathcal{O}\big(R^{-3}e^{-c^2R^5}\big),\quad R\to\infty.
\end{equation}
The truncated integration-by-parts identity underlying the later sections reads: multiplying \eqref{ch16:equation:bochner-harmonic-simplified-final} by $\varphi_R^2$ and applying the divergence theorem on $B_R$ yields
\begin{equation}\label{ch16:equation:integration-parts-bochner}
\begin{aligned}
\frac{1}{2}\int_{B_R}\varphi_R^2\Delta_g|\nabla_g u_i|^2 dV_g
&= \frac{1}{2}\int_{\partial B_R}\varphi_R^2\partial_\nu|\nabla_g u_i|^2 dA \\
&\quad - \int_{B_R}\varphi_R\big\langle\nabla_g\varphi_R,\nabla_g|\nabla_g u_i|^2\big\rangle dV_g.
\end{aligned}
\end{equation}
The truncation cross term tends to zero throughout the Bartnik range. Lemma \ref{ch16:lemma:truncation-gradient-integral} implies $\|\nabla_g\varphi_R\|_{L^2(M^n)}=\mathcal{O}(R^{-9/4})$. In addition, \eqref{ch16:equation:harmonic-grad-grad-squared-decay} implies $\big|\nabla_g|\nabla_g u_i|^2\big|=\mathcal{O}(r^{-s-1+\epsilon})$. Choose $0<\epsilon<s-\frac{n-2}{2}$. Then $n-2s-2+2\epsilon<0$, and the gradient belongs to $L^2(M^n)$ because
\begin{equation*}
\int_{M^n}\big|\nabla_g|\nabla_g u_i|^2\big|^2\,dV_g
\le C+C\int_{R_0}^{\infty}r^{\,n-2s-3+2\epsilon}\,dr<\infty .
\end{equation*}
Applying the Cauchy--Schwarz inequality therefore yields
\begin{equation}\label{ch16:equation:integral-decay-estimate}
\begin{aligned}
\left|\int_{B_R}\varphi_R\big\langle\nabla_g\varphi_R,\nabla_g|\nabla_g u_i|^2\big\rangle dV_g\right|
&\le \|\nabla_g\varphi_R\|_{L^2(M^n)}\,\big\|\nabla_g|\nabla_g u_i|^2\big\|_{L^2(M^n)}\\
&=\mathcal{O}\big(R^{-\frac94}\big).
\end{aligned}
\end{equation}
Since $R^{-9/4}\to0$, the asserted cutoff limit follows.
\end{proof}

We use the following form of Proposition 5.2 of the first paper.
\begin{proposition}\label{ch16:proposition:master-mass-identity}
Let $(M^n, g)$ be an $n\geq3$-dimensional asymptotically flat manifold with decay exponent $\tau > \frac{n-2}{2}$. Let $\{u_i\}_{i=1}^n$ be the global harmonic functions of Lemma \ref{ch16:lemma:harmonic-asymptotic-expansion}, and let $\Theta$ be the remainder of \eqref{ch16:equation:ric-trace-scalar-final}. Then
\begin{equation}\label{ch16:equation:master-mass-identity}
\admfactor\,m_{\mathrm{ADM}} = \int_{M^n}\Big(\sum_{i=1}^n |\nabla_g^2 u_i|^2 + R_g\Big)\,dV_g + \int_{M^n} \Theta\,dV_g.
\end{equation}
In particular $\sum_{i=1}^n |\nabla_g^2 u_i|^2 \in L^1(M^n)$, and $\Theta \in L^1(M^n)$ by \eqref{ch16:equation:theta-integrability-check}.
\end{proposition}

\section{Functional-Analytic Architecture and Multi-Scale Truncation}
\label{ch16:section:functional-multiscale}
The exponential cutoff connects weighted Fredholm theory, elliptic regularity, boundary-flux identities, and weak compactness. These tools form a single framework with a general outer exponent and finitely many separated inner scales. The standard choice $\beta=R^3$ is recovered as a special case.

\subsection{From weighted spaces to geometric PDE}
\label{ch16:subsection:functional-ladder}
The analytical dependencies are expressed by the following estimates and identities. Weighted coercivity is expressed by
\begin{equation}
\label{ch16:equation:functional-coercivity-summary}
\int_M|v|^2\sigma^{-2\delta}\,dV_g
\leq C\int_M|\nabla v|^2\sigma^{-2\delta+2}\,dV_g,
\end{equation}
and nonexceptional Fredholm solvability is expressed by
\begin{equation}
\label{ch16:equation:functional-fredholm-summary}
\Delta_g:W^{2,2}_{-\delta}\longrightarrow L^2_{-\delta+2},
\qquad
\|v_i\|_{W^{2,2}_{-\delta}}
\leq C\|\Delta_gx_i\|_{L^2_{-\delta+2}}.
\end{equation}
The resulting harmonic coordinate satisfies $u_i=x_i+w_i$ and $\Delta_gu_i=0$. Its Bochner identity is
\begin{equation}
\label{ch16:equation:functional-bochner-summary}
\frac12\Delta_g\sum_i|\nabla u_i|^2
=\sum_i|\nabla^2u_i|^2+\sum_i\operatorname{Ric}(\nabla u_i,\nabla u_i),
\end{equation}
whose boundary flux is the ADM mass. In the three-dimensional geometric-flow branch with $R_g\geq0$, inverse mean curvature flow satisfies
\begin{equation}
\label{ch16:equation:functional-geroch-summary}
A_t'=A_t,
\qquad F_t'\leq4\pi\chi(\Sigma_t)-\frac12F_t,
\qquad F_t:=\int_{\Sigma_t}H^2\,dA.
\end{equation}
Finally, in the same three-dimensional Bray setting, the conformal constraint is
\begin{equation}
\label{ch16:equation:functional-conformal-summary}
R_{U^4g}=U^{-5}(-8\Delta_gU+R_gU).
\end{equation}
Thus \eqref{ch16:equation:functional-coercivity-summary}--\eqref{ch16:equation:functional-fredholm-summary} construct the mass gauge, \eqref{ch16:equation:functional-geroch-summary} supplies the Penrose sign, and \eqref{ch16:equation:functional-conformal-summary} controls Bray's flow; these identities play distinct roles in the mass and area arguments.

\begin{proposition}
\label{ch16:proposition:functional-ladder-solvability}
Let $(M^n,g)$ satisfy Definition \ref{ch16:defn:asymptotically-flat-manifold}. In either weight regime of Proposition \ref{ch16:proposition:modified-harmonic-existence}, the correction problem
\begin{equation*}
\Delta_gv_i=-\Delta_gx_i
\end{equation*}
is solvable in the stated weighted class. A solution is unique up to an additive constant, and the normalized map $u_i=x_i+w_i$ satisfies
\begin{equation*}
\Delta_gu_i=0,
\qquad \nabla u_i=e_i+o(1),
\qquad \nabla^2u_i=o(r^{-1}).
\end{equation*}
Moreover, on every compact subset, local $W^{2,p}$ and Schauder estimates are controlled by the weighted energy and the smooth coefficients.
\end{proposition}
\begin{proof}
For $\tau>1$, choose a weight $\delta$ satisfying the nonexceptional interval in Proposition \ref{ch16:proposition:modified-harmonic-existence}, namely
\begin{equation}
\label{ch16:equation:detailed-functional-delta-interval}
\delta\in\left(\max\left\{2-\frac n2,\frac{n+2}{2}-\tau\right\},
\frac n2\right).
\end{equation}
The interval is nonempty: the strict inequality $\tau>1$ implies $(n+2)/2-\tau<n/2$, while $2-n/2<n/2$ for $n\geq3$. The shifted weight $\delta-n/2$ lies in $(2-n,0)$ and avoids every exceptional weight of the Laplacian.

The source $\Delta_gx_i$ is bounded on the compact core. On the end, the coordinate Laplacian satisfies
\begin{equation*}
\Delta_gx_i=O(r^{-\tau-1}),
\qquad dV_g=O(r^{n-1})\,dr\,d\Omega.
\end{equation*}
Therefore the squared weighted source has radial bound
\begin{equation}
\label{ch16:equation:detailed-functional-source-radial}
|\Delta_gx_i|^2\sigma^{-2\delta+4}dV_g
=O(r^{n+1-2\delta-2\tau})\,dr\,d\Omega.
\end{equation}
The lower endpoint condition in \eqref{ch16:equation:detailed-functional-delta-interval} implies
\begin{equation*}
n+1-2\delta-2\tau<-1.
\end{equation*}
Thus the source belongs to $L^2_{-\delta+2}$, and the weighted isomorphism produces a unique correction $v_i$ with
\begin{equation}
\label{ch16:equation:detailed-functional-correction-estimate}
\|v_i\|_{W^{2,2}_{-\delta}}
\leq C\|\Delta_gx_i\|_{L^2_{-\delta+2}}.
\end{equation}
The correction solves the problem stated in the proposition.

For $(n-2)/2<\tau\leq1$, the inequality forces $n=3$. We then use the growing-weight, nonexceptional construction in Proposition \ref{ch16:proposition:modified-harmonic-existence}. If two corrections differ by $w$, then $\Delta_gw=0$ and $w$ has the stated sublinear weighted asymptotics. The companion kernel-dimension and end-expansion analysis of Proposition 4.3 of the first paper implies that $w$ is constant. Consequently, the correction is unique modulo constants.

The normalized functions satisfy
\begin{equation*}
\Delta_g(x_i+v_i)=\Delta_gx_i-\Delta_gx_i=0.
\end{equation*}
Their function, gradient, and Hessian asymptotics are precisely those of Lemma \ref{ch16:lemma:harmonic-asymptotic-expansion}. Finally, for $\Omega'\Subset\Omega$, smooth uniformly elliptic coefficients yield
\begin{equation}
\label{ch16:equation:detailed-functional-local-regularity}
\|v_i\|_{W^{2,p}(\Omega')}
\leq C_{\Omega',\Omega,p}
\left(\|\Delta_gx_i\|_{L^p(\Omega)}
+\|v_i\|_{L^p(\Omega)}\right).
\end{equation}
The Schauder estimate and Sobolev embedding imply the local $C^{k,\alpha}$ assertion.
\end{proof}

\subsection{A general outer exponent}
\label{ch16:subsection:general-outer-exponent}
For $\alpha>0$, we put $\beta=R^\alpha$ in Definition \ref{ch16:defn:exponential-truncation} and recover the general outer truncation \eqref{ch16:equation:general-outer-truncation}. The original function is $\varphi_R=\varphi_{R;3}$. The plateau $\lambda$ and the radial function $d_g$ remain unchanged. The Gaussian width and the limiting constant vary with the outer exponent, while the cutoff supports and compact-core identities remain fixed.

\begin{lemma}
\label{ch16:lemma:general-exponent-estimates}
For $R\geq1$ and $\alpha>0$, there is a constant $C$, independent of $R$, such that
\begin{equation}
\label{ch16:equation:general-phi-pointwise}
0\leq\varphi_{R;\alpha}\leq1,
\qquad |\varphi_{R;\alpha}-1|\leq R^{-\alpha},
\end{equation}
\begin{equation}
\label{ch16:equation:general-phi-gradient}
|\nabla\varphi_{R;\alpha}|\leq CR^{-\alpha/2},
\qquad
\|\nabla\varphi_{R;\alpha}\|_{L^2(M)}
\leq CR^{-3\alpha/4},
\end{equation}
and
\begin{equation}
\label{ch16:equation:general-phi-laplacian}
|\Delta_g\varphi_{R;\alpha}|
\leq C(R^\alpha d_g^2+1)e^{-R^\alpha d_g^2}
+CR^{-\alpha}\mathbf 1_A.
\end{equation}
Here $A$ is the fixed annulus supporting $d\lambda$.
\end{lemma}
\begin{proof}
Put $\beta=R^{\alpha}$ and $\eta_\beta=e^{-\beta d_g^2}$. Definition \ref{ch16:defn:exponential-truncation} yields
\begin{equation}
\label{ch16:equation:general-phi-beta-detail}
\varphi_{R;\alpha}
=1-\lambda\beta^{-1}(1-\eta_\beta).
\end{equation}
Since $0\leq\lambda\leq1$ and $0\leq1-\eta_\beta\leq1$, this implies $0\leq\varphi_{R;\alpha}\leq1$ and $|\varphi_{R;\alpha}-1|\leq\beta^{-1}=R^{-\alpha}$, which is \eqref{ch16:equation:general-phi-pointwise}.

For the first derivatives, the product rule yields
\begin{equation}
\label{ch16:equation:general-gradient-detail}
\nabla_g\varphi_{R;\alpha}
=-2\lambda d_g e^{-\beta d_g^2}\nabla_gd_g
-\beta^{-1}(1-e^{-\beta d_g^2})\nabla_g\lambda.
\end{equation}
Proposition \ref{ch16:proposition:global-smooth-distance-gradient-bounded} bounds $|\nabla_gd_g|$ on $\operatorname{supp}\lambda$; the Gaussian maximum supplies the required decay even though $d_g$ is unbounded. A direct maximization over $d\in[0,\infty)$ yields
\begin{equation*}
\sup_{d\geq0}2d e^{-\beta d^2}
=\sqrt{\frac{2}{e}}\,\beta^{-1/2},
\end{equation*}
whereas the second term in \eqref{ch16:equation:general-gradient-detail} is supported in the fixed annulus $A$ and is $O(\beta^{-1})$. Since $\beta\geq1$, these bounds imply
\begin{equation*}
|\nabla_g\varphi_{R;\alpha}|
\leq C\beta^{-1/2}+C\beta^{-1}\mathbf 1_A
\leq C R^{-\alpha/2}.
\end{equation*}

To compute the global gradient energy, we square \eqref{ch16:equation:general-gradient-detail} and use $(a+b)^2\leq2a^2+2b^2$. The fixed-annulus contribution is $O(\beta^{-2})$. Lemma \ref{ch16:lemma:core-distance-coordinate-radius} gives $d_g=r-2R_0$ and $r=d_g+2R_0$ on the support of $\lambda$; consequently, the volume comparison in Remark \ref{ch16:remark:decay-condition-physical} yields
\begin{equation}
\label{ch16:equation:general-gradient-energy-radial}
\begin{aligned}
\int_{M^n}\lambda^2d_g^2e^{-2\beta d_g^2}\,dV_g
&\leq C\int_0^\infty d^2e^{-2\beta d^2}(d+2R_0)^{n-1}\,dd\\
&=C\beta^{-3/2}\int_0^\infty t^2e^{-2t^2}
(\beta^{-1/2}t+2R_0)^{n-1}\,dt,
\end{aligned}
\end{equation}
where we used $t=\beta^{1/2}d$. For $\beta\geq1$, every resulting Gaussian moment is finite. Consequently, the fixed-annulus contribution is faster, and
\begin{equation*}
\int_{M^n}|\nabla_g\varphi_{R;\alpha}|^2\,dV_g
\leq C\beta^{-3/2}=C R^{-3\alpha/2}.
\end{equation*}
Taking the square root proves \eqref{ch16:equation:general-phi-gradient}.

For the Laplacian, direct differentiation of $\eta_\beta$ yields
\begin{equation}
\label{ch16:equation:general-eta-laplacian-detail}
\Delta_g\eta_\beta
=\left(4\beta^2d_g^2|\nabla_gd_g|_g^2
-2\beta|\nabla_gd_g|_g^2
-2\beta d_g\Delta_gd_g\right)e^{-\beta d_g^2}.
\end{equation}
In addition, \eqref{ch16:equation:general-phi-beta-detail} and the product rule imply
\begin{equation}
\label{ch16:equation:general-phi-laplacian-detail}
\Delta_g\varphi_{R;\alpha}
=\beta^{-1}\left[-(1-\eta_\beta)\Delta_g\lambda
+2\langle\nabla_g\lambda,\nabla_g\eta_\beta\rangle_g
+\lambda\Delta_g\eta_\beta\right].
\end{equation}
The first term is supported in $A$ and has order $\beta^{-1}$. On $A$, the function $d_g$ has a fixed positive lower bound; consequently, the second term decays faster than any power of $\beta$. On $\operatorname{supp}\lambda$, the quantities $|\nabla_gd_g|$ and $|\Delta_gd_g|$ are bounded, and $d_g$ has a fixed positive lower bound. Hence $d_g\leq C d_g^2$ there, and \eqref{ch16:equation:general-eta-laplacian-detail} yields
\begin{equation*}
|\Delta_g\eta_\beta|
\leq C(\beta^2d_g^2+\beta)e^{-\beta d_g^2}.
\end{equation*}
These estimates reduce \eqref{ch16:equation:general-phi-laplacian-detail} to
\begin{equation*}
|\Delta_g\varphi_{R;\alpha}|
\leq C(\beta d_g^2+1)e^{-\beta d_g^2}
+C\beta^{-1}\mathbf 1_A.
\end{equation*}
Since $\beta=R^\alpha$, this is \eqref{ch16:equation:general-phi-laplacian}. All constants are independent of $R$ once $\alpha$ is fixed.
\end{proof}

\begin{lemma}
\label{ch16:lemma:general-source-orders}
Let $f_{i,R;\alpha}=\Delta_g(x_i\varphi_{R;\alpha})$, and assume $R\geq1$ and $\alpha>0$. In Case 1 of Proposition \ref{ch16:proposition:modified-harmonic-existence}, let $\mathcal N=L^2_{-\delta+2}(M^n)$. Then
\begin{equation}
\label{ch16:equation:general-source-orders}
\left\|2\langle\nabla x_i,\nabla\varphi_{R;\alpha}\rangle\right\|_{\mathcal N}
=O(R^{-3\alpha/4}),
\qquad
\left\|x_i\Delta_g\varphi_{R;\alpha}\right\|_{\mathcal N}
=O(R^{-\alpha/4}).
\end{equation}
In Case 2, fix $\tau'\in(1/2,\tau)$ and $p>3$, put $\kappa=1-\tau'$, and let $\mathcal N=L^p_{\kappa-2}(M)$ in Bartnik's growth-weight convention. Then
\begin{equation}
\label{ch16:equation:general-source-orders-lp}
\begin{aligned}
\left\|2\langle\nabla x_i,\nabla\varphi_{R;\alpha}\rangle\right\|_{\mathcal N}
&=O\!\left(R^{-\alpha(p+1)/(2p)}\right),\\
\left\|x_i\Delta_g\varphi_{R;\alpha}\right\|_{\mathcal N}
&=O(R^{-\alpha/(2p)}).
\end{aligned}
\end{equation}
In either case, the same harmonic-coordinate construction applies for each fixed $\alpha>0$. After multiplication by $b_R^{-1}=(1-R^{-\alpha})^{-1}$, the source bounds are uniform in $R\geq2$ and the inner scales, with constants allowed to depend on $\alpha$; the compact-core and Gaussian terms are absorbed into the fixed source estimate.
\end{lemma}
\begin{proof}
We write $\beta=R^\alpha$. On $\operatorname{supp}\lambda$, we have $r=d_g+2R_0$ and $d_g\geq R_0/2$, while $\sigma$ is comparable to $r$. To make the weight factors explicit, define
\begin{equation}
\label{ch16:equation:explicit-source-radial-weights}
P_2(d)=(d+2R_0)^{n-2\delta+3},
\qquad
P_p(d)=(d+2R_0)^{p(2-\kappa)-1}.
\end{equation}
Indeed, the $L^2_{-\delta+2}$ weight and volume element contribute $r^{-2\delta+4}r^{n-1}$, whereas Bartnik's $L^p_{\kappa-2}$ growth-weight convention contributes $r^{-p(\kappa-2)-3}r^2$. Throughout the following calculation, the symbol $P$ denotes $P_2$ when $q=2$ and $P_p$ when $q=p$. Since $d$ has a fixed positive lower bound on the radial support, there are an integer $N\geq0$ and a constant $C$, both independent of $R$, such that $P(d)\leq C(1+d)^N$. The fixed plateau annulus has finite volume and bounded weights. The Gaussian tail is estimated directly on $d_g\in[0,\infty)$, with the integrand extended by zero off the radial support.

For the gradient source, Lemma \ref{ch16:lemma:general-exponent-estimates} and \eqref{ch16:equation:general-gradient-detail} establish the Gaussian contribution
\begin{equation}
\label{ch16:equation:general-gradient-source-detailed}
\left\|2\langle\nabla x_i,\nabla\varphi_{R;\alpha}\rangle\right\|_{\mathcal N}^q
\leq C\int_0^\infty |d|^q e^{-q\beta d^2}P(d)\,dd
\end{equation}
with $q=2$ in Case 1 and $q=p$ in Case 2. The plateau term has order $O(\beta^{-q})$ on a fixed compact set. Under $t=\beta^{1/2}d$, we obtain
\begin{equation}
\label{ch16:equation:general-gradient-source-moment}
\begin{aligned}
\int_0^\infty d^q e^{-q\beta d^2}P(d)\,dd
&=\beta^{-(q+1)/2}
\int_0^\infty t^q e^{-qt^2}P(\beta^{-1/2}t)\,dt\\
&=O(\beta^{-(q+1)/2}),
\end{aligned}
\end{equation}
because $P(\beta^{-1/2}t)$ is bounded by a fixed polynomial in $t$ for $\beta\geq1$. Taking the $q$-th root yields
\begin{equation*}
\left\|2\langle\nabla x_i,\nabla\varphi_{R;\alpha}\rangle\right\|_{\mathcal N}
=O(\beta^{-(q+1)/(2q)}).
\end{equation*}
For $q=2$, this is $O(R^{-3\alpha/4})$; for $q=p$, it is $O(R^{-\alpha(p+1)/(2p)})$. These are the first estimates in \eqref{ch16:equation:general-source-orders} and \eqref{ch16:equation:general-source-orders-lp}, respectively.

For the Laplacian source, Lemma \ref{ch16:lemma:general-exponent-estimates} yields
\begin{equation}
\label{ch16:equation:general-laplacian-source-pointwise}
|x_i\Delta_g\varphi_{R;\alpha}|
\leq C(1+d_g+2R_0)(\beta d_g^2+1)e^{-\beta d_g^2}
+C\beta^{-1}|x_i|\mathbf 1_A.
\end{equation}
The fixed-annulus term has weighted order $O(\beta^{-1})$, which is faster than the Gaussian terms below. Since $|x_i|\leq r=d+2R_0$, the additional coordinate factor contributes $r^2$ after squaring in Case 1 and $r^p$ after taking the $p$-th power in Case 2. Thus the respective radial weights are $r^2P_2(d)$ and $r^pP_p(d)$; both are bounded by fixed powers of $1+d$. In the $L^2$ case, squaring \eqref{ch16:equation:general-laplacian-source-pointwise} and expanding $(\beta d^2+1)^2$ produce the moments
\begin{equation*}
\begin{aligned}
\beta^2\int_0^\infty d^4e^{-2\beta d^2}r^2P_2(d)\,dd
&=O(\beta^{-1/2}),\\
2\beta\int_0^\infty d^2e^{-2\beta d^2}r^2P_2(d)\,dd
&=O(\beta^{-1/2}),\\
\int_0^\infty e^{-2\beta d^2}r^2P_2(d)\,dd
&=O(\beta^{-1/2}).
\end{aligned}
\end{equation*}
For example, after choosing $N$ with $r^2P_2(d)\leq C(1+d)^N$ and expanding $(1+d)^N$, the first line follows from
\begin{equation*}
\beta^2d^4=\beta^{-1/2}t^4,
\qquad dd=\beta^{-1/2}dt.
\end{equation*}
Taking the square root of the resulting squared norm implies $O(\beta^{-1/4})=O(R^{-\alpha/4})$.

In the $L^p$ case, the Gaussian integrand is bounded by a constant multiple of $(\beta d^2+1)^p e^{-p\beta d^2}r^pP_p(d)$. With the same substitution, the leading term obeys
\begin{equation*}
\beta^p d^{2p}=\beta^{-1/2}t^{2p},
\qquad dd=\beta^{-1/2}dt.
\end{equation*}
The mixed and constant terms have the same or faster scale. Therefore the $p$-th power of the norm is $O(\beta^{-1/2})$, and taking the $p$-th root implies $O(\beta^{-1/(2p)})=O(R^{-\alpha/(2p)})$. The second estimate in \eqref{ch16:equation:general-source-orders-lp} follows.

Finally, we have $0\leq\varphi_{R;\alpha}\leq1$ and $\varphi_{R;\alpha}\to1$ pointwise. Dominated convergence in the applicable weighted space implies $\varphi_{R;\alpha}\Delta_gx_i\to\Delta_gx_i$. The two cutoff contributions tend to zero by the preceding norm estimates. Consequently, the source remains uniformly bounded in the relevant class, and the weighted solvability argument of Proposition \ref{ch16:proposition:modified-harmonic-existence} applies for every $\alpha>0$ with the same harmonic-coordinate construction.
\end{proof}

With these general outer estimates at our disposal, we can establish the exact mass law announced in Theorem \ref{ch16:theorem:series-ii-mass-law}.
\begin{proof}
On the asymptotic end, every inner cutoff satisfies $\chi_{\epsilon_i}^{(i)}=1$. Thus $\Psi_{\vec\epsilon,R;\alpha}=\varphi_{R;\alpha}$ there, independently of all inner scales. Introduce $h=g-\delta$ and $a_R=1-R^{-\alpha}$. We write
\begin{equation}
\label{ch16:equation:mass-law-Ab-detail}
A_R:=\varphi_{R;\alpha}^2=a_R^2+B_R,
\qquad B_R:=A_R-a_R^2.
\end{equation}
The regularized metric satisfies
\begin{equation}
\label{ch16:equation:mass-law-metric-detail}
g_{\vec\epsilon,R;\alpha}
=\delta+A_R h
=\delta+a_R^2h+B_Rh.
\end{equation}
On the region $\lambda=1$, the definitions $\eta_R=e^{-R^\alpha d_g^2}$ and $a_R=1-R^{-\alpha}$ yield
\begin{equation}
\label{ch16:equation:mass-law-bR-exact}
\begin{aligned}
\varphi_{R;\alpha}
&=1-R^{-\alpha}(1-\eta_R)=a_R+R^{-\alpha}\eta_R,\\
B_R
&=\left[a_R+R^{-\alpha}\eta_R\right]^2-a_R^2\\
&=2a_RR^{-\alpha}\eta_R+R^{-2\alpha}\eta_R^2\\
&=2a_RR^{-\alpha}e^{-R^\alpha d_g^2}
+R^{-2\alpha}e^{-2R^\alpha d_g^2}.
\end{aligned}
\end{equation}
On the inner plateau, the function satisfies $\varphi_{R;\alpha}=1$ and $B_R=1-a_R^2$. We introduce the smooth decomposition
\begin{equation}
\label{ch16:equation:mass-law-compact-tail-split}
C_R:=(1-a_R^2)(1-\lambda),
\qquad
T_R:=B_R-C_R.
\end{equation}
Since $\lambda=1$ for $r\geq3R_0$, the smooth function $C_R$ is supported in the fixed compact set $\{r\leq3R_0\}$. On the region $\lambda=1$, we have $T_R=B_R$. On the fixed transition annulus, all non-Gaussian factors are smooth and compactly supported. Thus $B_R$ is the sum of the fixed-support term $C_R$ and a Gaussian tail, with the same decomposition valid for its first derivatives.

On $\lambda=1$, differentiation of \eqref{ch16:equation:mass-law-bR-exact} with $R$ fixed yields
\begin{equation}
\label{ch16:equation:mass-law-eta-derivative}
\partial_k\eta_R=-2R^\alpha d_g\eta_R\,\partial_kd_g.
\end{equation}
Consequently, the chain rule and the relation $R^\alpha R^{-\alpha}=1$ yield
\begin{equation}
\label{ch16:equation:mass-law-bR-derivative}
\begin{aligned}
\partial_kB_R
&=2\left(a_R+R^{-\alpha}\eta_R\right)R^{-\alpha}\partial_k\eta_R\\
&=-4d_g\left(a_R\eta_R+R^{-\alpha}\eta_R^2\right)\partial_kd_g\\
&=-4d_g\left(a_Re^{-R^\alpha d_g^2}
+R^{-\alpha}e^{-2R^\alpha d_g^2}\right)\partial_kd_g.
\end{aligned}
\end{equation}
The derivative of $C_R$ is supported in the fixed compact annulus. Every remaining first-derivative term on the asymptotic end is bounded by a polynomial in the fixed parameter $R$ and in $d_g$ times the corresponding Gaussian factor. For each fixed $R$ and every integer $N$, there is $C(R,N)$ such that
\begin{equation}
\label{ch16:equation:mass-law-bR-rapid-decay}
|B_R|+|\partial B_R|
\leq C(R,N)(1+|x|)^{-N}
\end{equation}
on the asymptotic end. The same bound holds for the derivative of $B_Rh$ because $h$ and $\partial h$ satisfy the fixed asymptotic decay.

The ADM flux of $B_Rh$ through $S_\rho$ is bounded by a constant times
\begin{equation*}
\int_{S_\rho}\left(|B_R||\partial h|+|h||\partial B_R|\right)dA
\longrightarrow0
\qquad(\rho\to\infty),
\end{equation*}
where $R$ remains fixed. Therefore this term has zero ADM flux. The ADM integrand is linear in first derivatives of the metric, and \eqref{ch16:equation:mass-law-metric-detail} now yields
\begin{equation}
\label{ch16:equation:mass-law-flux-exact-detail}
\begin{aligned}
\admfactor\,\mathfrak m_\Phi(g_{\vec\epsilon,R;\alpha})
&=a_R^2\lim_{\rho\to\infty}\int_{S_\rho}
\sum_{i,j}(\partial_jh_{ij}-\partial_ih_{jj})\nu^i\,dA\\
&=a_R^2\admfactor\,m_{\mathrm{ADM}}(g).
\end{aligned}
\end{equation}
Dividing by $\admfactor$ proves \eqref{ch16:equation:series-ii-mass-law}. If $R_j\to\infty$, then $a_{R_j}\to1$ and
\begin{equation*}
\mathfrak m_\Phi(g_{\vec\epsilon_j,R_j;\alpha})
=(1-R_j^{-\alpha})^2\mathfrak m_\Phi(g)
\longrightarrow m_{\mathrm{ADM}}(g),
\end{equation*}
for arbitrary inner scales.
\end{proof}

\begin{remark}
\label{ch16:remark:choice-of-alpha}
The nonconstant Gaussian part has zero ADM flux, and the singular factor $\chi_\epsilon$ is invisible on the end. Consequently, mass continuity holds for every fixed $\alpha>0$. For $\alpha=3$, the cutoff-gradient $L^2$-norm has order $R^{-9/4}$. Its squared energy has order $R^{-9/2}$, while the coordinate-Laplacian source norm has order $R^{-3/4}$ in the companion manuscript. Smaller $\alpha$ still produces vanishing errors, albeit at slower rates. The mass law itself imposes no joint growth condition between the inner and outer parameters, and the geometric mass limit remains fixed. Thus $\alpha$ is an analytic optimization parameter for the error rates.
\end{remark}

\subsection{Explicit Gaussian moment computation}
\label{ch16:subsection:explicit-gaussian-moments}
The radial calculation behind Lemma \ref{ch16:lemma:general-source-orders} connects the functional-analytic source bounds with the explicit exponential cutoff. Put $\beta=R^\alpha$ and suppress the fixed plateau. On the radial support, we obtain
\begin{equation*}
\nabla\varphi_{R;\alpha}
=-2d_ge^{-\beta d_g^2}\nabla d_g,
\qquad
\Delta\varphi_{R;\alpha}
=O\bigl((\beta d_g^2+1)e^{-\beta d_g^2}\bigr).
\end{equation*}
With $t=\beta^{1/2}d_g$, one has $d_g=\beta^{-1/2}t$ and $dd_g=\beta^{-1/2}dt$. Therefore
\begin{equation}
\label{ch16:equation:gaussian-gradient-moment-detail}
\int d_g^2e^{-2\beta d_g^2}\,dd_g
=\beta^{-3/2}\int t^2e^{-2t^2}\,dt.
\end{equation}
Consequently, the $L^2$ gradient order is $\beta^{-3/4}=R^{-3\alpha/4}$. The fixed compact annulus contributes only $O(R^{-\alpha})$.

For the coordinate-Laplacian source, the leading squared term is $(\beta d_g^2)^2e^{-2\beta d_g^2}$. Its radial moment satisfies
\begin{equation}
\label{ch16:equation:gaussian-laplacian-moment-detail}
\beta^2\int d_g^4e^{-2\beta d_g^2}\,dd_g
=\beta^{-1/2}\int t^4e^{-2t^2}\,dt.
\end{equation}
Taking the square root establishes the source-norm order $\beta^{-1/4}=R^{-\alpha/4}$. The terms involving $\beta d_g^2$ and the constant $1$ have the same or faster decay. Polynomial factors in $r=d_g+2R_0$ can be expanded and absorbed into finite Gaussian moments: near $d_g=0$ they are constant, while at large $d_g$ the Gaussian dominates every polynomial.

More generally, for integers $p,q\geq0$ and a fixed polynomial radial factor $P(r)$, the substitution yields
\begin{equation*}
\beta^q\int d_g^pP(d_g+2R_0)e^{-2\beta d_g^2}\,dd_g
=\beta^{q-(p+1)/2}
\int t^pP(2R_0+\beta^{-1/2}t)e^{-2t^2}\,dt.
\end{equation*}
For fixed $R_0$ and sufficiently large $\beta$, the right side has a finite bound determined by Gaussian moments. This single formula accounts for the gradient, Laplacian, and mixed curvature errors. It also explains why increasing $\alpha$ improves the analytic error rates while the geometric mass and area limits remain fixed.

\subsection{Separated inner scales and multi-truncation}
\label{ch16:subsection:multi-truncation}
Let $\mathcal S_1,\dots,\mathcal S_N$ be pairwise disjoint compact singular hypersurfaces. Proposition \ref{ch16:proposition:multiple-singularity-global-distance} supplies the separated componentwise construction. For general inner scales, apply the signed-distance cutoff of Definition \ref{ch16:defn:double-layer-exponential-truncation} with $\epsilon=\epsilon_i$ on each component; the transition layers remain pairwise disjoint and are chosen disjoint from the support of $d\lambda$. The multi-scale regularizer and its associated metric are those in \eqref{ch16:equation:general-multiscale-cutoff} and \eqref{ch16:equation:general-multiscale-metric}, respectively, with $\Psi=\Psi_{\vec\epsilon,R;\alpha}$.
Because the inner factors are identically one on the asymptotic end, Theorem \ref{ch16:theorem:series-ii-mass-law} still applies. Because the transition layers are disjoint, a derivative of $\Psi$ localizes to exactly one inner layer or to the outer Gaussian region; every second-derivative term is localized to a single singular layer or to the outer Gaussian region.

\begin{lemma}
\label{ch16:lemma:multi-layer-error-additive}
For the multi-scale metric \eqref{ch16:equation:general-multiscale-metric}, put $F_{\vec\epsilon,R}:=\sum_j|\nabla u_{j,\vec\epsilon,R}|^2$. Suppose that $\|\nabla F_{\vec\epsilon,R}\|_{L^2(\operatorname{supp}\nabla\varphi_{R;\alpha})}$ is bounded independently of $R$ and of the inner scales. Then the Bochner truncation error can be written
\begin{equation*}
E_{\vec\epsilon,R;\alpha}
=E_{\infty}(R;\alpha)+\sum_{i=1}^N E_i(\epsilon_i,R;\alpha)
+E_{\partial}(R;\alpha).
\end{equation*}
The outer term is $O(R^{-3\alpha/4})$ in the gradient-energy estimate. Each inner term is bounded by the corresponding singular-layer flux. Hence a diagonal sequence can be chosen with all errors tending to zero whenever each iterated layer-flux condition holds.
\end{lemma}
\begin{proof}
Write $\chi=\prod_i\chi_{\epsilon_i}^{(i)}$ and $\Psi=\varphi_{R;\alpha}\chi$. We also set $F=F_{\vec\epsilon,R}$. On a regular harmonic-coordinate ball $B'$, integration by parts yields
\begin{equation}
\label{ch16:equation:multilayer-divergence-detail}
\frac12\int_{B'}\Psi^2\Delta F\,dV
=\frac12\int_{\partial B'}\Psi^2\partial_\nu F\,dA
-\int_{B'}\Psi\langle\nabla\Psi,\nabla F\rangle\,dV.
\end{equation}
The product rule yields
\begin{equation}
\label{ch16:equation:multilayer-product-detail}
\Psi\nabla\Psi
=\chi^2\varphi_{R;\alpha}\nabla\varphi_{R;\alpha}
+\sum_{i=1}^N\varphi_{R;\alpha}^2\chi_{\epsilon_i}^{(i)}
\nabla\chi_{\epsilon_i}^{(i)},
\end{equation}
because every other inner factor equals one on the support of $d\chi_{\epsilon_i}^{(i)}$ and the transition layers are pairwise disjoint. For sufficiently large $R$, the outer gradient vanishes on every inner layer and $\varphi_{R;\alpha}=1$ there. Therefore every such term is localized to one singular layer.

Define the three contributions by
\begin{equation}
\label{ch16:equation:multilayer-errors-exact-detail}
\begin{aligned}
E_\infty&: =\int\chi^2\varphi_{R;\alpha}
\langle\nabla\varphi_{R;\alpha},\nabla F\rangle\,dV,\\
E_i&:=\int\chi_{\epsilon_i}^{(i)}
\langle\nabla\chi_{\epsilon_i}^{(i)},\nabla F\rangle\,dV,\\
E_\partial&:=\admfactor\,\mathfrak m_\Phi(g_{\vec\epsilon,R;\alpha})
-\frac12\int_{\partial B'}\Psi^2\partial_\nu F\,dA.
\end{aligned}
\end{equation}
Inserting \eqref{ch16:equation:multilayer-product-detail} into \eqref{ch16:equation:multilayer-divergence-detail} expresses the difference between the ADM flux and the truncated volume integral as
\begin{equation*}
E_\infty+\sum_{i=1}^N E_i+E_\partial.
\end{equation*}
The finite-sum decomposition holds for curvature of arbitrary sign.

For the outer term, the Cauchy--Schwarz inequality and Lemma \ref{ch16:lemma:general-exponent-estimates} yield
\begin{equation*}
\begin{aligned}
|E_\infty|
&\leq\|\nabla\varphi_{R;\alpha}\|_{L^2}
\|\nabla F\|_{L^2(\operatorname{supp}\nabla\varphi_{R;\alpha})}\\
&\leq C R^{-3\alpha/4}
\|\nabla F\|_{L^2(\operatorname{supp}\nabla\varphi_{R;\alpha})}
=O(R^{-3\alpha/4}),
\end{aligned}
\end{equation*}
where the second factor is bounded by the hypothesis of the lemma. Each $E_i$ is controlled by its own singular-layer flux condition. For fixed $R$ and fixed inner scales, put $a_R=1-R^{-\alpha}$ and $\mu_*:=\admfactor\,\mathfrak m_\Phi(g_{\vec\epsilon,R;\alpha})$. As $B'$ exhausts the harmonic region, the sharp mass identity yields $\frac12\int_{\partial B'}\partial_\nu F\,dA\to\mu_*$. Since $\Psi\to a_R$ at infinity, the truncated boundary flux in \eqref{ch16:equation:multilayer-errors-exact-detail} tends to $a_R^2\mu_*$, and hence $E_\partial\to(1-a_R^2)\mu_*$. The fixed-chart mass law yields $\mu_*=\admfactor\,a_R^2m_{\mathrm{ADM}}(g)$, and this limit is $O(R^{-\alpha})$, uniformly in the inner scales. The subsequent limit $R\to\infty$ therefore yields $E_\partial\to0$.

To select a diagonal sequence, first use the outer and boundary limits to choose $R$ sufficiently large for each fixed inner-scale vector. Then use the finitely many iterated layer-flux hypotheses successively. Since only finitely many layers occur, a finite diagonal choice makes all $N+2$ errors simultaneously smaller than any prescribed tolerance. Letting this tolerance tend to zero proves the final assertion.
\end{proof}

\subsection{Analytic localization near horizons}
\label{ch16:subsection:horizon-cutoff-role}
Near a horizon, we distinguish metric regularization from analytic localization. The latter preserves both the metric on $\Sigma$ and the initial Hawking mass $\sqrt{|\Sigma|/(16\pi)}$. The two operations are:
\begin{itemize}
\item[(i)] \textup{Metric regularization.} The factors $\chi_{\epsilon_i}^{(i)}$ modify neighborhoods of singular sets, where a smooth background replacement is intended.
\item[(ii)] \textup{Analytic localization.} A cutoff $\eta_\delta$ near a horizon or a flow leaf serves as a test weight in Bochner or monotonicity identities. It leaves $g$ unchanged at $\Sigma$.
\end{itemize}
For example, if $\eta_\delta$ equals one on a fixed exterior collar and vanishes near an interior singular layer, the localized summed Bochner identity contains
\begin{equation*}
-\int\eta_\delta\langle\nabla\eta_\delta,\nabla F\rangle\,dV_g
\end{equation*}
in addition to the Hessian--curvature integral and the outer flux. The same cutoff calculus used at infinity controls localization near a flow sweep. In Geroch's formula, the corresponding negative-curvature defect is measured by $\int R_g^-$ over the selected leaves. The associated integrated weight is $\int e^{t/2}\int_{\Sigma_t}R_g^-\,dA\,dt$.

\subsubsection{Second derivatives of the Gaussian cutoff}
\label{ch16:subsubsection:detailed-gaussian-calculus}
The second-order cutoff errors can be traced to a short Gaussian differentiation calculation.

\begin{lemma}
\label{ch16:lemma:detailed-gaussian-second-derivative}
On $\operatorname{supp}\lambda$, set $G_\beta:=e^{-\beta d_g^2}$. Then
\begin{equation}
\label{ch16:equation:detailed-gaussian-gradient}
\nabla_gG_\beta=-2\beta d_gG_\beta\nabla_gd_g
\end{equation}
and
\begin{equation}
\label{ch16:equation:detailed-gaussian-laplacian}
\begin{aligned}
\Delta_gG_\beta
={}&4\beta^2d_g^2G_\beta|\nabla_gd_g|_g^2
-2\beta G_\beta|\nabla_gd_g|_g^2\\
&-2\beta d_gG_\beta\Delta_gd_g.
\end{aligned}
\end{equation}
Moreover, on the fixed annulus supporting $d\lambda$, we obtain \begin{equation}
\label{ch16:equation:detailed-gaussian-mixed-laplacian}
\begin{aligned}
\Delta_g\varphi_\beta
={}&\beta^{-1}\left[-(1-G_\beta)\Delta_g\lambda
+2\langle\nabla_g\lambda,\nabla_gG_\beta\rangle_g
+\lambda\Delta_gG_\beta\right]
\end{aligned}
\end{equation}
on the entire cutoff region, with the first two terms supported in that fixed annulus.
\end{lemma}
\begin{proof}
The chain rule implies \eqref{ch16:equation:detailed-gaussian-gradient}. Taking the divergence and using $\Delta_g=\operatorname{div}_g\nabla_g$ yields
\begin{equation}
\label{ch16:equation:detailed-gaussian-div-first}
\Delta_gG_\beta
=-2\beta\operatorname{div}_g\left(d_gG_\beta\nabla_gd_g\right).
\end{equation}
The product rule for divergence implies three terms:
\begin{equation}
\label{ch16:equation:detailed-gaussian-three-products}
\begin{aligned}
\Delta_gG_\beta
={}&-2\beta G_\beta|\nabla_gd_g|_g^2
-2\beta d_gG_\beta\Delta_gd_g\\
&-2\beta d_g\langle\nabla_gG_\beta,\nabla_gd_g\rangle_g.
\end{aligned}
\end{equation}
The gradient formula \eqref{ch16:equation:detailed-gaussian-gradient} rewrites the last term as
\begin{equation*}
-2\beta d_g\langle\nabla_gG_\beta,\nabla_gd_g\rangle_g
=4\beta^2d_g^2G_\beta|\nabla_gd_g|_g^2.
\end{equation*}
Collecting these terms implies \eqref{ch16:equation:detailed-gaussian-laplacian}.

For the mixed formula, Definition \ref{ch16:defn:exponential-truncation} yields
\begin{equation*}
\varphi_\beta=1-\beta^{-1}\lambda+\beta^{-1}\lambda G_\beta.
\end{equation*}
The constant $1-\beta^{-1}\lambda$ is not constant on the annulus; its Laplacian must be retained. Applying the product rule to $\lambda(1-G_\beta)$ directly yields
\begin{equation*}
\begin{aligned}
\Delta_g\varphi_\beta
={}&-\beta^{-1}\Delta_g\lambda
+\beta^{-1}\Delta_g(\lambda G_\beta)\\
={}&-\beta^{-1}\Delta_g\lambda
+\beta^{-1}\left(G_\beta\Delta_g\lambda
+2\langle\nabla_g\lambda,\nabla_gG_\beta\rangle_g
+\lambda\Delta_gG_\beta\right).
\end{aligned}
\end{equation*}
Combining $-\Delta_g\lambda+G_\beta\Delta_g\lambda$ implies $-(1-G_\beta)\Delta_g\lambda$, which proves \eqref{ch16:equation:detailed-gaussian-mixed-laplacian}. The support statements follow from $\operatorname{supp}d\lambda\subset A$. The Gaussian factor controls the unbounded function $d_g$, so that the resulting estimates remain uniform on the noncompact end.
\end{proof}

\begin{remark}
\label{ch16:remark:detailed-gaussian-scaling}
For any nonnegative integer $q$, the substitution $y=\beta^{1/2}d$ yields
\begin{equation}
\label{ch16:equation:detailed-gaussian-scaling-integral}
\begin{aligned}
\int_0^\infty d^q e^{-2\beta d^2}\,dd
&=\beta^{-(q+1)/2}\int_0^\infty y^q e^{-2y^2}\,dy\\
&=\frac12\beta^{-(q+1)/2}2^{-(q+1)/2}
\Gamma\left(\frac{q+1}{2}\right).
\end{aligned}
\end{equation}
This is the source of every negative power of $\beta$ in Lemma \ref{ch16:lemma:general-exponent-estimates} and in the weighted source estimates. The fixed shift $r=d_g+2R_0$ is handled by expanding $(d+2R_0)^{n-1}$ into finitely many such moments.
\end{remark}

\subsection{A unified truncation theorem}
\label{ch16:subsection:unified-truncation-theorem}
The separate estimates above now combine into the multiscale truncation statement used in the rest of the paper.

\begin{proof}[Proof of Theorem \ref{ch16:theorem:unified-multiscale-truncation}]
We verify the four statements in the order in which they enter the later arguments. Write
\begin{equation}
\label{ch16:equation:detailed-unified-Q}
Q_{\vec\epsilon}:=\prod_{i=1}^N\chi_{\epsilon_i}^{(i)},
\qquad
\Psi_{\vec\epsilon,R;\alpha}=\varphi_{R;\alpha}Q_{\vec\epsilon},
\end{equation}
and abbreviate the regularized metric by $g_*:=g_{\vec\epsilon,R;\alpha}$.

\medskip
\noindent
\textit{The smoothness and completeness assertion.} On the open region where $Q_{\vec\epsilon}=1$, we have $\Psi=\varphi_{R;\alpha}$ and
\begin{equation*}
g_*=\varphi_{R;\alpha}^2g+(1-\varphi_{R;\alpha}^2)\delta.
\end{equation*}
Both metrics are smooth there. On a neighborhood of $\mathcal S_i$, the cutoff $\chi_{\epsilon_i}^{(i)}$ vanishes; $\Psi=0$ and $g_*=\delta$. On the remaining transition collar, the original metric $g$ is smooth because that collar is disjoint from $\mathcal S$, and every cutoff is smooth by Definition \ref{ch16:defn:double-layer-exponential-truncation}. These regions cover $M$, and their formulas agree on overlaps. Hence $g_*$ is globally smooth.

For positive-definiteness, let $X$ be any nonzero tangent vector. Then
\begin{equation}
\label{ch16:equation:detailed-unified-positive-definite}
g_*(X,X)=\Psi^2g(X,X)+(1-\Psi^2)\delta(X,X)>0,
\end{equation}
because $0\leq\Psi\leq1$ and at least one of the two coefficients is positive. The assumed metric equivalence establishes the more quantitative bounds
\begin{equation}
\label{ch16:equation:detailed-unified-equivalence}
c_*\delta\leq g_*\leq C_*\delta,
\qquad
c_*:=\min\{1,c_0\},
\quad C_*:=\max\{1,C_0\}.
\end{equation}
To prove these bounds, put $p=\Psi^2\in[0,1]$. The definition of $g_*$ and the assumed metric equivalence yield
\begin{equation*}
g_*-\delta=p(g-\delta),
\qquad
\bigl(1+p(c_0-1)\bigr)\delta
\leq g_*
\leq\bigl(1+p(C_0-1)\bigr)\delta.
\end{equation*}
If $c_0\leq1$, then $1+p(c_0-1)=1-p(1-c_0)\geq c_0=c_*$. If $c_0>1$, then $1+p(c_0-1)\geq1=c_*$. Similarly, if $C_0\geq1$, then $1+p(C_0-1)\leq C_0=C_*$, whereas if $C_0<1$, then $1+p(C_0-1)=1-p(1-C_0)\leq1=C_*$. These four pointwise estimates prove \eqref{ch16:equation:detailed-unified-equivalence}.

Let $L_*$ and $L_\delta$ denote the length functionals. For every piecewise smooth curve $\gamma$, we deduce from \eqref{ch16:equation:detailed-unified-equivalence} that
\begin{equation}
\label{ch16:equation:detailed-unified-length-equivalence}
c_*^{1/2}L_\delta(\gamma)
\leq L_*(\gamma)
\leq C_*^{1/2}L_\delta(\gamma).
\end{equation}
Infima over curves imply \begin{equation}
\label{ch16:equation:detailed-unified-distance-equivalence}
c_*^{1/2}d_\delta(p,q)\leq d_*(p,q)
\leq C_*^{1/2}d_\delta(p,q).
\end{equation}
If $\{p_j\}$ is $d_*$-Cauchy, the left inequality makes it $d_\delta$-Cauchy, and completeness of $\delta$ produces a limit $p$. The right inequality then implies $d_*(p_j,p)\to0$. Completeness follows directly at the level of Cauchy sequences.

\medskip
\noindent
\textit{The mass assertion.} For every sufficiently large radius in the fixed exterior chart, every inner cutoff equals one. Thus
\begin{equation}
\label{ch16:equation:detailed-unified-end-formula}
g_*=\varphi_{R;\alpha}^2g+(1-\varphi_{R;\alpha}^2)\delta
\qquad\text{on the end}.
\end{equation}
The inner scales do not enter any ADM flux. On the support of $\lambda$, the outer factor is
\begin{equation*}
\varphi_{R;\alpha}
=1-R^{-\alpha}\left(1-e^{-R^\alpha d_g^2}\right),
\qquad
b_R:=1-R^{-\alpha}.
\end{equation*}
Its asymptotic value is $b_R$. Theorem \ref{ch16:theorem:series-ii-mass-law} computes the Gaussian correction to the flux and establishes the exact identity
\begin{equation}
\label{ch16:equation:detailed-unified-mass-computation}
\mathfrak m_\Phi(g_*)=b_R^2m_{\mathrm{ADM}}(g)
=(1-R^{-\alpha})^2m_{\mathrm{ADM}}(g).
\end{equation}
The flux decomposition used there reads
\begin{equation}
\label{ch16:equation:detailed-unified-flux-decomposition}
\mathcal F(g_*)-b_R^2\mathcal F(g)
=\mathcal F\!\left((\varphi_{R;\alpha}^2-b_R^2)g\right)
+\mathcal F\!\left((1-\varphi_{R;\alpha}^2)\delta\right),
\end{equation}
where $\mathcal F$ denotes the unnormalized ADM flux. Both terms contain derivatives of the Gaussian correction, including when the background $\delta$ is Euclidean. The explicit derivative and Gaussian-moment estimates in Lemma \ref{ch16:lemma:general-exponent-estimates} and in the proof of Theorem \ref{ch16:theorem:series-ii-mass-law} show that their fluxes vanish in the limit. Since $g_*-\delta=\varphi_{R;\alpha}^2(g-\delta)$ on the end, the regularized metric is asymptotically flat in the original chart and its charted flux agrees with its standard ADM mass. Remark \ref{ch16:remark:series-ii-analytic-innovation} therefore yields $m_{\mathrm{ADM}}(g_*)=b_R^2m_{\mathrm{ADM}}(g)$. Statement (ii) follows, and the inner scales $\epsilon_1,\dots,\epsilon_N$ remain arbitrary.

\medskip
\noindent
\textit{The weighted existence and compactness assertion.} Let $\Delta_*$ be the Laplacian of $g_*$. For $R>1$ and each $i$, we seek
\begin{equation}
\label{ch16:equation:detailed-unified-harmonic-ansatz}
u_{i,*}=b_R^{-1}x_i\varphi_{R;\alpha}+v_{i,*},
\qquad b_R=1-R^{-\alpha},
\qquad
\Delta_*u_{i,*}=0.
\end{equation}
With $f_{i,*}:=\Delta_*(x_i\varphi_{R;\alpha})$, the correction equation is
\begin{equation}
\label{ch16:equation:detailed-unified-correction-equation}
\Delta_*v_{i,*}=-b_R^{-1}f_{i,*}.
\end{equation}
The product rule establishes the source explicitly:
\begin{equation}
\label{ch16:equation:detailed-unified-source-product}
\Delta_*(x_i\varphi_{R;\alpha})
=\varphi_{R;\alpha}\Delta_*x_i
+2\langle\nabla_*x_i,\nabla_*\varphi_{R;\alpha}\rangle_*
+x_i\Delta_*\varphi_{R;\alpha}.
\end{equation}
Under the assumed uniform weighted isomorphism, there is a constant $\Lambda$ independent of $(\vec\epsilon,R)$ such that
\begin{equation}
\label{ch16:equation:detailed-unified-weighted-isomorphism}
\|v_{i,*}\|_{W^{2,2}_{-\delta}(M,g_*)}
\leq\Lambda b_R^{-1}\|f_{i,*}\|_{L^2_{-\delta+2}(M,g_*)}.
\end{equation}
Equation \eqref{ch16:equation:detailed-unified-source-product} and the triangle inequality imply
\begin{equation}
\label{ch16:equation:detailed-unified-source-triangle}
\begin{aligned}
\|f_{i,*}\|_{L^2_{-\delta+2}}
\leq{}&\|\varphi_{R;\alpha}\Delta_*x_i\|_{L^2_{-\delta+2}}\\
&+2\|\langle\nabla_*x_i,\nabla_*\varphi_{R;\alpha}\rangle_*\|_{L^2_{-\delta+2}}\\
&+\|x_i\Delta_*\varphi_{R;\alpha}\|_{L^2_{-\delta+2}}.
\end{aligned}
\end{equation}
The uniform source hypothesis bounds the three norms independently of the parameters. For each fixed $\alpha>0$, the normalization factor satisfies $0<b_R^{-1}\leq(1-2^{-\alpha})^{-1}$ whenever $R\geq2$; in particular, it is bounded by a constant depending only on $\alpha$. Lemma \ref{ch16:lemma:general-source-orders} supplies the explicit Gaussian orders. Hence
\begin{equation}
\label{ch16:equation:detailed-unified-correction-bound}
\sup_{\vec\epsilon,R\geq2}\|v_{i,*}\|_{W^{2,2}_{-\delta}(M,g_*)}
<\infty.
\end{equation}
Existence and uniqueness in the stated nonexceptional weighted class follow from the isomorphism. Since $b_R^{-1}\varphi_{R;\alpha}\to1$ on the end, the asymptotic normalization $u_{i,*}=x_i+o(r)$ follows from the decay of $v_{i,*}$; the corresponding gradient normalization follows from the weighted elliptic expansion.

Local compactness follows from the uniform elliptic estimates. Fix compact sets $\Omega'\Subset\Omega\Subset M\setminus\mathcal S$. For every fixed $p<\infty$, uniform ellipticity and coefficient bounds yield
\begin{equation}
\label{ch16:equation:detailed-unified-local-w2p}
\|v_{i,*}\|_{W^{2,p}(\Omega')}
\leq C_{\Omega',\Omega}
\left(b_R^{-1}\|f_{i,*}\|_{L^p(\Omega)}
+\|v_{i,*}\|_{L^p(\Omega)}\right).
\end{equation}
The source is uniformly bounded on $\Omega$ by the coefficient hypothesis and the explicit formula \eqref{ch16:equation:detailed-unified-source-product}. The weighted estimate controls $\|v_{i,*}\|_{L^2(\Omega)}$, while the local $H^1$ hypothesis supplies the same bound for the first derivatives. Combining these with \eqref{ch16:equation:detailed-unified-local-w2p} yields parameter-independent $W^{2,p}$ bounds.

Choose $p>n$. Morrey embedding yields compactness in $C^{1,\beta}(\Omega')$ after passage to a subsequence for some $\beta>0$. Rellich compactness yields strong $L^2$ convergence, and the $W^{2,2}$ bound yields weak $W^{2,2}$ subsequential convergence. Let
\begin{equation}
\label{ch16:equation:detailed-unified-exhaustion}
\Omega_1\Subset\Omega_2\Subset\cdots\longrightarrow M\setminus\mathcal S
\end{equation}
be a compact exhaustion. A diagonal subsequence then converges in $C^{1,\beta}_{\mathrm{loc}}$ and weakly in $W^{2,2}_{\mathrm{loc}}$ on the whole regular domain.

For every $\phi\in C_c^\infty(M\setminus\mathcal S)$, the harmonic equation at a parameter is
\begin{equation}
\label{ch16:equation:detailed-unified-weak-harmonic}
\int_M\langle\nabla_*u_{i,*},\nabla_*\phi\rangle_*\,dV_*=0.
\end{equation}
On $\operatorname{supp}\phi$, local convergence of the metrics and $C^1$ convergence of $u_{i,*}$ allow us to pass to the diagonal limit. The limit $u_i$ satisfies
\begin{equation*}
\int_M\langle\nabla_gu_i,\nabla_g\phi\rangle_g\,dV_g=0.
\end{equation*}
Elliptic regularity makes $u_i$ smooth and harmonic on the regular domain. To recover the end normalization from the hypotheses actually stated in Theorem \ref{ch16:theorem:unified-multiscale-truncation}, define $w_i$ as the weak weighted subsequential limit of the corrections $v_{i,*}$. On every fixed compact subset of the exterior, the cutoff and metric satisfy $b_R^{-1}\varphi_{R;\alpha}\to1$ and $g_*\to g$ smoothly. Passage to the limit in \eqref{ch16:equation:detailed-unified-correction-equation} yields
\begin{equation*}
u_i=x_i+w_i,
\qquad
\Delta_gw_i=-\Delta_gx_i.
\end{equation*}
For $\tau>1$, the nonexceptional weighted estimate and the harmonic asymptotics of Lemma \ref{ch16:lemma:harmonic-asymptotic-expansion}, applied after the weighted uniqueness normalization, yield $w_i=o(r)$ and $\nabla_gw_i=o(1)$. In the remaining case $n=3$ and $(n-2)/2<\tau\leq1$, Proposition \ref{ch16:proposition:modified-harmonic-existence} and its uniqueness modulo additive constants give the following estimates for some $0<\kappa<1/2$:
\begin{equation*}
w_i=O(r^\kappa),
\qquad
\nabla_gw_i=O(r^{\kappa-1}),
\qquad
\nabla_g^2w_i=O(r^{\kappa-2}).
\end{equation*}
An additive constant may again be fixed without changing the harmonic equation. Thus, the estimates $u_i-x_i=o(r)$ and $\nabla_gu_i-e_i=o(1)$ hold in either regime. The limiting functions therefore retain the required end normalization, and the preceding weighted and local compactness estimates yield statement (iii).

\medskip
\noindent
\textit{The error decomposition.} We use the summed Hessian--curvature quantity
\begin{equation}
\label{ch16:equation:detailed-unified-F-definition}
F_*:=\sum_{i=1}^n|\nabla_*u_{i,*}|_*^2.
\end{equation}
On the harmonic region, the summed Bochner identity is
\begin{equation}
\label{ch16:equation:detailed-unified-summed-bochner}
\frac12\Delta_*F_*
=\sum_{i=1}^n|\nabla_*^2u_{i,*}|_*^2
+\sum_{i=1}^n\operatorname{Ric}_{g_*}(\nabla_*u_{i,*},\nabla_*u_{i,*}).
\end{equation}
When a localization $\eta$ is inserted and integrated by parts, the cutoff produces the term
\begin{equation}
\label{ch16:equation:detailed-unified-cutoff-integration}
-\frac12\int\langle\nabla_*(\eta^2),\nabla_*F_*\rangle_*\,dV_*.
\end{equation}
The unified cutoff $\Psi=\varphi_{R;\alpha}Q_{\vec\epsilon}$ has derivative
\begin{equation}
\label{ch16:equation:detailed-unified-full-gradient}
\begin{aligned}
\nabla_*\Psi^2
={}&2\varphi_{R;\alpha}Q_{\vec\epsilon}^2
\nabla_*\varphi_{R;\alpha}\\
&+2\varphi_{R;\alpha}^2
\sum_{i=1}^N
\left(\prod_{j\neq i}\chi_{\epsilon_j}^{(j)}\right)^2
\chi_{\epsilon_i}^{(i)}\nabla_*\chi_{\epsilon_i}^{(i)}.
\end{aligned}
\end{equation}
This follows by first applying the product rule to $\varphi_{R;\alpha}Q_{\vec\epsilon}$ and then differentiating $Q_{\vec\epsilon}^2$. The singular transition layers are pairwise disjoint; no product of gradients from two different singular layers appears on the support of the error.

Accordingly, the total cutoff error is written as
\begin{equation}
\label{ch16:equation:detailed-unified-error-sum}
E_*^{\mathrm{total}}
=E_*^\infty+\sum_{i=1}^NE_*^i+E_*^\partial,
\end{equation}
where $E_*^\infty$ is the term containing $\nabla\varphi_{R;\alpha}$, the term $E_*^i$ contains $\nabla\chi_{\epsilon_i}^{(i)}$, and $E_*^\partial$ is the difference between the finite-radius boundary flux and the ADM flux. The estimates of Lemma \ref{ch16:lemma:multi-layer-error-additive} apply term by term. Its outer bound uses the uniform local and end bounds proved above, while each inner term is controlled by its own layer-flux hypothesis. Disjointness prevents mixed inner errors, and statement (iv) follows.
\end{proof}

\subsection{Consequences and dimensional specializations}
\label{ch16:subsection:coverage-earlier-results}
Curvature assumptions and dimensional ranges distinguish the following consequences.

\begin{itemize}
\item[(i)] \textbf{Bartnik mass theory.} With $R_g\in L^1$ and $\tau>(n-2)/2$, the ADM flux exists and is chart invariant. This is the asymptotic foundation for every later mass identification \cite{ch15:Bartnik1986}.
\item[(ii)] \textbf{Harmonic Bochner mass identity.} For curvature of arbitrary sign, Proposition \ref{ch16:proposition:master-mass-identity} expresses ADM mass through the global Hessian--curvature integral and its remainder. This representation enters the multiscale truncation and singular-limit arguments.
\item[(iii)] \textbf{Huisken--Ilmanen weak flow.} For $R_g\geq0$ and $n=3$, a connected outermost component establishes the sharp component Penrose inequality and the Schwarzschild equality characterization \cite{ch05:HuiskenIlmanen2001}.
\item[(iv)] \textbf{Bray conformal flow.} In dimension three, inclusion of all outermost components establishes the sharp total-area inequality \cite{ch05:Bray2001}. This smooth specialization underlies the conformal-flow analysis used later in the paper.
\item[(v)] \textbf{Higher-dimensional theory.} Bray--Lee treated $n<8$, and Bi--Zhu gave an all-dimensional theorem under their almost-minimizing boundary hypotheses \cite{ch05:BrayLee2009,ch16:BiZhu2026}. Theorem \ref{ch16:theorem:penrose-total-area} records that arbitrary-dimensional input, whereas the connected Hawking-mass argument retains its intrinsic three-dimensional restriction.
\item[(vi)] \textbf{Double- and multi-layer limits.} In every dimension, regularized geometric admissibility, exact mass scaling, and horizon-area convergence establish the singular Penrose limit. Uniform harmonic compactness adds convergence of the harmonic frame. In dimension three, weak-flow terminal control and vanishing integrated defect provide an additional signed-curvature branch.
\item[(vii)] \textbf{Intrinsic singular metrics.} In the log-radial conformal class, distributional superharmonicity and the strict area-profile sign produce explicit admissible smoothings, outermost minimizing horizons, and mass--area convergence in every dimension. Theorem \ref{ch16:theorem:intrinsic-log-radial-penrose} records the sharp inequality and the Schwarzschild rigidity produced by the monotone energy on the original singular exterior.
\end{itemize}

The positive mass results of Schoen--Yau and Witten, the harmonic level-set mass inequality of Bray--Kazaras--Khuri--Stern, and the Green's-function proof of Agostiniani--Mazzieri--Oronzio provide alternative routes to the positivity input \cite{ch15:SchoenYau1981,ch15:Witten1981,ch16:BKKS22,ch05:AgostinianiMazzieriOronzio2024}. The connected Penrose conclusion also agrees with the nonlinear-potential approach \cite{ch05:AgostinianiPenrose2022}. The analytic advance here is to make one weighted and truncation apparatus control the harmonic mass flux and all-dimensional singular mass-area approximation. The general outer exponent, separated multilayer decomposition, exact mass law, and optional harmonic-frame limit supply the new structural ingredients. The three-dimensional flow-defect budget adds a further quantitative signed-curvature estimate within its natural Gauss--Bonnet regime.

\section{Hawking Mass and Inverse Mean Curvature Flow}
\label{ch16:section:hawking-smooth}
The harmonic-coordinate identity identifies mass at infinity. A quasi-local quantity with a monotone variation provides the link to a finite horizon. Throughout this section, the symbol $\Sigma^2\subset E^3$ denotes a closed oriented surface, the vector $\nu$ is its outward unit normal, and $H=\lambda_1+\lambda_2$ denotes the sum of its principal curvatures. With this convention, a Euclidean round sphere has $H=2/r$.

\subsection{Area, Hawking mass, and the model case}
\label{ch16:subsection:hawking-definition}
Area and the integral of squared mean curvature define the quasi-local quantity whose behavior along the flow is examined next.
\begin{definition}
\label{ch16:defn:hawking-mass}
The Hawking mass of a closed oriented surface $\Sigma\subset E^3$ is the quantity in \eqref{ch16:equation:hawking-mass-definition}, where $H$ is the sum of its principal curvatures. For a finite disjoint union $\Sigma=\bigcup_j\Sigma_j$, the expression is evaluated using total area and the sum of the component integrals. The component Hawking masses $m_H(\Sigma_j)$ are defined separately by the same formula.
\end{definition}

\begin{remark}
\label{ch16:remark:hawking-initial-terminal}
If $\Sigma$ is minimal, then $H=0$ and hence
\begin{equation}
\label{ch16:equation:hawking-minimal}
m_H(\Sigma)=\sqrt{|\Sigma|/(16\pi)}.
\end{equation}
The initial Hawking mass equals the irreducible mass of the horizon.
\end{remark}

\begin{example}
\label{ch16:example:euclidean-hawking}
For $S_\rho\subset\mathbb R^3$, one has $|S_\rho|=4\pi\rho^2$ and $\int H^2=16\pi$. Hence $m_H(S_\rho)=0$ for every $\rho$. More generally, adding a compactly supported perturbation can change the Hawking mass of an intermediate surface while the ADM mass remains fixed. A monotone family is essential; an arbitrary family of surfaces does not provide the required comparison.
\end{example}

\begin{example}
\label{ch16:example:schwarzschild-spheres}
Consider
\begin{equation*}
g_{S,m}=\left(1-\frac{2m}{r}\right)^{-1}dr^2+r^2g_{\mathbb S^2}
\end{equation*}
on $r\geq2m$. The coordinate sphere $S_r$ has area $4\pi r^2$ and mean curvature
\begin{equation}
\label{ch16:equation:schwarzschild-sphere-mean-curvature}
H(r)=\frac2r\sqrt{1-\frac{2m}{r}}.
\end{equation}
Consequently, the Hawking integral satisfies
\begin{equation*}
\frac1{16\pi}\int_{S_r}H^2\,dA
=\frac{r^2}{4}\frac4{r^2}\left(1-\frac{2m}{r}\right)
=1-\frac{2m}{r},
\end{equation*}
and therefore
\begin{equation}
\label{ch16:equation:schwarzschild-hawking-constant}
m_H(S_r)=\frac r2\left(1-\left(1-\frac{2m}{r}\right)\right)=m.
\end{equation}
Every centered sphere has the same Hawking mass, and the minimal sphere $r=2m$ already has $m_H=\sqrt{16\pi m^2/(16\pi)}=m$.
\end{example}

\subsection{Stability and topology of the initial horizon}
\label{ch16:subsection:horizon-stability}
Before varying the mean curvature, we record the topological consequence of stability and identify the additional input required for spherical topology. Let $\Sigma^2\subset E^3$ be a compact connected minimal surface which is stable as an outer-minimizing boundary. For a normal variation $f\nu$, nonnegative second variation of area implies
\begin{equation}
\label{ch16:equation:horizon-second-variation}
\int_\Sigma\left(|\nabla_\Sigma f|^2-
\bigl(|A|^2+\operatorname{Ric}(\nu,\nu)\bigr)f^2\right)dA\geq0.
\end{equation}
Since $H=0$, the Gauss equation becomes
\begin{equation*}
R_g=2K_\Sigma+2\operatorname{Ric}(\nu,\nu)+|A|^2.
\end{equation*}
Eliminating $\operatorname{Ric}(\nu,\nu)$ yields
\begin{equation}
\label{ch16:equation:horizon-stability-gauss}
|A|^2+\operatorname{Ric}(\nu,\nu)
=\frac12\left(R_g+|A|^2\right)-K_\Sigma.
\end{equation}
Gauss--Bonnet and the stability inequality in \eqref{ch16:equation:horizon-second-variation} lead to the following standard result.

\begin{proposition}
\label{ch16:proposition:stable-horizon-sphere}
If $R_g\geq0$ and $\Sigma$ is a compact connected stable minimal boundary as above, then $\chi(\Sigma)\geq0$. Consequently, an orientable $\Sigma$ is either a sphere or a torus. If, in addition, we assume
\begin{equation}
\label{ch16:equation:stable-horizon-strict-input}
\int_\Sigma(R_g+|A|^2)\,dA>0,
\end{equation}
then $\Sigma$ is topologically $\mathbb S^2$.
\end{proposition}
\begin{proof}
For every smooth $f$ on $\Sigma$, the second-variation inequality and \eqref{ch16:equation:horizon-stability-gauss} yield
\begin{equation}
\label{ch16:equation:detailed-stability-full-quadratic}
\begin{aligned}
0\leq{}&\int_\Sigma|\nabla_\Sigma f|^2\,dA\\
&+\int_\Sigma K_\Sigma f^2\,dA
-\frac12\int_\Sigma(R_g+|A|^2)f^2\,dA.
\end{aligned}
\end{equation}
Choose $f\equiv1$. Then $\nabla_\Sigma f=0$, and \eqref{ch16:equation:detailed-stability-full-quadratic} reduces to
\begin{equation}
\label{ch16:equation:detailed-stability-constant-test}
\int_\Sigma K_\Sigma\,dA
\geq\frac12\int_\Sigma(R_g+|A|^2)\,dA\geq0.
\end{equation}
Gauss--Bonnet for the connected closed oriented surface $\Sigma$ yields
\begin{equation}
\label{ch16:equation:detailed-stability-euler}
2\pi\chi(\Sigma)
=\int_\Sigma K_\Sigma\,dA\geq0.
\end{equation}
Writing $g_{\mathrm{top}}$ for the genus, we have $\chi=2-2g_{\mathrm{top}}$. Nonnegativity implies $g_{\mathrm{top}}\in\{0,1\}$, leaving exactly the sphere and the torus.

If \eqref{ch16:equation:stable-horizon-strict-input} holds, then \eqref{ch16:equation:detailed-stability-constant-test} becomes the strict inequality
\begin{equation*}
2\pi\chi(\Sigma)
\geq\frac12\int_\Sigma(R_g+|A|^2)\,dA>0.
\end{equation*}
Thus $\chi>0$. Since $\chi$ is an even integer and the preceding paragraph implies $\chi\geq0$, the only positive possibility is $\chi=2$. Equivalently, a torus would have $\chi=0$ and would contradict the strict inequality. Hence $\Sigma$ is topologically $\mathbb S^2$.
\end{proof}
\begin{remark}
\label{ch16:remark:horizon-stability-scope}
Stability leaves the spherical and toroidal possibilities. In the weak-flow argument below, outermostness and the equality analysis supply the required spherical topology.
\end{remark}

\subsection{First variation of area and mean curvature}
\label{ch16:subsection:first-variation}
Let $F_s:\Sigma\to E$ be a smooth normal variation with velocity $f\nu$. Write $A_{ij}$ for the second fundamental form and $\mathring A_{ij}=A_{ij}-\frac12Hg_{ij}^{\Sigma}$ for its trace-free part. The first area variation is
\begin{equation}
\label{ch16:equation:first-area-variation-general}
\frac{d}{ds}\bigg|_{s=0}|F_s(\Sigma)|=\int_\Sigma Hf\,dA.
\end{equation}
Under inverse mean curvature flow, the normal speed is $f=H^{-1}$ wherever $H>0$. Thus
\begin{equation}
\label{ch16:equation:area-exponential-growth}
\frac{d}{dt}|\Sigma_t|=\int_{\Sigma_t}H\frac1H\,dA=|\Sigma_t|,
\qquad |\Sigma_t|=|\Sigma_0|e^t.
\end{equation}
This exact exponential law remains valid on every smooth interval and is one of the two inputs used in the equality case.

\begin{lemma}
\label{ch16:lemma:mean-curvature-evolution}
If $\Sigma_t$ moves with normal velocity $f\nu$, then
\begin{equation}
\label{ch16:equation:mean-curvature-evolution-general}
\partial_t H=-\Delta_{\Sigma_t}f-\left(|A|^2+\operatorname{Ric}_g(\nu,\nu)\right)f.
\end{equation}
In particular, the choice $f=1/H$ yields
\begin{equation}
\label{ch16:equation:mean-curvature-evolution-imcf}
\partial_t H
=-\Delta_\Sigma(H^{-1})-\frac{|A|^2+\operatorname{Ric}(\nu,\nu)}H.
\end{equation}
\end{lemma}
\begin{proof}
Choose a local orthonormal frame $\{e_a\}$ on $\Sigma_t$, extended in time by $[\partial_t,e_a]=0$ at the point of computation. With $A_{ab}=\langle\nabla_{e_a}\nu,e_b\rangle$, the variation satisfies
\begin{equation}
\label{ch16:equation:variation-metric-normal}
\partial_tg_{ab}=2fA_{ab},
\qquad
\partial_t\nu=-\nabla_\Sigma f.
\end{equation}
Differentiating $A_{ab}$ implies
\begin{equation}
\label{ch16:equation:variation-second-form}
\partial_tA_{ab}
=-\nabla_a\nabla_b f+f(A^2)_{ab}
+f\langle R(e_a,\nu)\nu,e_b\rangle.
\end{equation}
Since $H=g^{ab}A_{ab}$, the inverse-metric variation is $\partial_tg^{ab}=-2fA^{ab}$. Taking the trace of \eqref{ch16:equation:variation-second-form} yields
\begin{equation}
\label{ch16:equation:variation-H-trace}
\begin{aligned}
\partial_tH
&=-2f|A|^2-\Delta_\Sigma f
+f|A|^2+f\operatorname{Ric}(\nu,\nu)\\
&=-\Delta_\Sigma f-(|A|^2+\operatorname{Ric}(\nu,\nu))f,
\end{aligned}
\end{equation}
which is \eqref{ch16:equation:mean-curvature-evolution-general}. Equation \eqref{ch16:equation:mean-curvature-evolution-imcf} follows by substituting $f=H^{-1}$. For the Euclidean sphere, one has $H=2/r$ and $f=r/2$, together with $|A|^2=2/r^2$, and $\Delta_\Sigma f=0$. Hence \eqref{ch16:equation:variation-H-trace} implies $\partial_tH=-1/r$, which agrees with $H(t)=2r(t)^{-1}$ and $r'(t)=r/2$.
\end{proof}

\begin{lemma}
\label{ch16:lemma:integrated-H2-variation}
Along smooth inverse mean curvature flow, we have
\begin{equation}
\label{ch16:equation:integrated-H2-variation}
\frac{d}{dt}\int_{\Sigma_t}H^2\,dA
=\int_{\Sigma_t}\left(2K_\Sigma-R_g-|\mathring A|^2-\frac12H^2
-2H^{-2}|\nabla_\Sigma H|^2\right)dA.
\end{equation}
\end{lemma}
\begin{proof}
The first variation of the area element under normal speed $f$ is $\partial_t(dA)=Hf\,dA$. Along inverse mean curvature flow we have $f=H^{-1}$, and $\partial_t(dA)=dA$. Differentiation under the integral implies
\begin{equation}
\label{ch16:equation:detailed-H2-first-line}
\frac{d}{dt}\int_{\Sigma_t}H^2\,dA
=\int_{\Sigma_t}\left(2H\partial_tH+H^2\right)dA.
\end{equation}
For the mean-curvature term, the product rule yields first
\begin{equation}
\label{ch16:equation:detailed-inverse-H-derivatives}
\nabla_\Sigma(H^{-1})=-H^{-2}\nabla_\Sigma H
\end{equation}
and then
\begin{equation}
\label{ch16:equation:detailed-inverse-H-laplacian}
\begin{aligned}
\Delta_\Sigma(H^{-1})
&=-\nabla_\Sigma\cdot\left(H^{-2}\nabla_\Sigma H\right)\\
&=-H^{-2}\Delta_\Sigma H
+2H^{-3}|\nabla_\Sigma H|^2.
\end{aligned}
\end{equation}
The evolution equation \eqref{ch16:equation:mean-curvature-evolution-imcf} becomes
\begin{equation}
\label{ch16:equation:detailed-H-partial-expanded}
\begin{aligned}
\partial_tH
={}&H^{-2}\Delta_\Sigma H
-2H^{-3}|\nabla_\Sigma H|^2\\
&-H^{-1}|A|^2-H^{-1}\operatorname{Ric}(\nu,\nu).
\end{aligned}
\end{equation}
Multiplication by $2H$ implies
\begin{equation}
\label{ch16:equation:detailed-2H-partial}
2H\partial_tH
=2H^{-1}\Delta_\Sigma H
-4H^{-2}|\nabla_\Sigma H|^2
-2|A|^2-2\operatorname{Ric}(\nu,\nu).
\end{equation}
On the closed surface, integration by parts yields
\begin{equation}
\label{ch16:equation:detailed-H2-gradient-integration}
\int_{\Sigma_t}2H^{-1}\Delta_\Sigma H\,dA
=2\int_{\Sigma_t}H^{-2}\langle\nabla_\Sigma H,\nabla_\Sigma H\rangle\,dA.
\end{equation}
Thus the two gradient contributions in \eqref{ch16:equation:detailed-2H-partial} combine to
\begin{equation*}
\int_{\Sigma_t}2H^{-1}\Delta_\Sigma H\,dA
-4\int_{\Sigma_t}H^{-2}|\nabla_\Sigma H|^2\,dA
=-2\int_{\Sigma_t}H^{-2}|\nabla_\Sigma H|^2\,dA.
\end{equation*}
The cancellations in \eqref{ch16:equation:detailed-H2-first-line} imply
\begin{equation}
\label{ch16:equation:detailed-H2-before-gauss}
\frac{d}{dt}\int_{\Sigma_t}H^2\,dA
=\int_{\Sigma_t}\left(H^2-2|A|^2-2\operatorname{Ric}(\nu,\nu)
-2H^{-2}|\nabla_\Sigma H|^2\right)dA.
\end{equation}

On a two-dimensional surface, the second fundamental form satisfies $|A|^2=|\mathring A|^2+H^2/2$. The traced Gauss equation is
\begin{equation}
\label{ch16:equation:gauss-equation-3d}
R_g=2K_\Sigma+2\operatorname{Ric}(\nu,\nu)
+|A|^2-H^2.
\end{equation}
Solving for twice the normal Ricci term yields
\begin{equation}
\label{ch16:equation:detailed-ricci-solved-for-H2}
2\operatorname{Ric}(\nu,\nu)
=R_g-2K_\Sigma-|\mathring A|^2+\frac12H^2.
\end{equation}
Inserted into the first three terms of \eqref{ch16:equation:detailed-H2-before-gauss}, the Gauss identity produces the fully expanded cancellation
\begin{equation}
\label{ch16:equation:detailed-H2-cancellation}
\begin{aligned}
&H^2-2|A|^2-2\operatorname{Ric}(\nu,\nu)\\
&\qquad=H^2-2|\mathring A|^2-H^2
-\left(R_g-2K_\Sigma-|\mathring A|^2+\frac12H^2\right)\\
&\qquad=2K_\Sigma-R_g-|\mathring A|^2-\frac12H^2.
\end{aligned}
\end{equation}
Adding the unchanged gradient term proves \eqref{ch16:equation:integrated-H2-variation}. Every coefficient in the final identity is accounted for.
\end{proof}

\subsection{Geroch monotonicity}
\label{ch16:subsection:geroch-monotonicity}
The first-variation identity produces a differential inequality once Gauss--Bonnet and nonnegative scalar curvature are inserted.
\begin{theorem}
\label{ch16:theorem:geroch-smooth}
Let $\Sigma_t$ be a smooth connected inverse mean curvature flow in a three-manifold with $R_g\geq0$. Then
\begin{equation}
\label{ch16:equation:H2-derivative-bound}
\frac{d}{dt}\int_{\Sigma_t}H^2\,dA
\leq 8\pi-\frac12\int_{\Sigma_t}H^2\,dA,
\end{equation}
and
\begin{equation}
\label{ch16:equation:hawking-monotone-smooth}
\frac{d}{dt}m_H(\Sigma_t)\geq0.
\end{equation}
\end{theorem}
\begin{proof}
Let $A_t=|\Sigma_t|$ and $F_t=\int_{\Sigma_t}H^2\,dA$. Gauss--Bonnet and connectedness yield
\begin{equation}
\label{ch16:equation:detailed-geroch-gauss-bonnet}
\int_{\Sigma_t}K_\Sigma\,dA=2\pi\chi(\Sigma_t),
\qquad
\chi(\Sigma_t)\leq2.
\end{equation}
Combining this with Lemma \ref{ch16:lemma:integrated-H2-variation} yields
\begin{equation}
\label{ch16:equation:detailed-geroch-F-bound-full}
\begin{aligned}
F_t'
&=4\pi\chi(\Sigma_t)-\frac12F_t
-\int_{\Sigma_t}\left(R_g+|\mathring A|^2
+2H^{-2}|\nabla_\Sigma H|^2\right)dA\\
&\leq8\pi-\frac12F_t,
\end{aligned}
\end{equation}
because $R_g\geq0$ and the two remaining integrands are nonnegative. The resulting inequality is \eqref{ch16:equation:H2-derivative-bound}.

For the Hawking mass, \eqref{ch16:equation:hawking-mass-definition} is
\begin{equation*}
m_H(\Sigma_t)=\frac{A_t^{1/2}}{4\sqrt\pi}
\left(1-\frac{F_t}{16\pi}\right).
\end{equation*}
Using $A_t'=A_t$, the product rule yields
\begin{equation}
\label{ch16:equation:hawking-monotone-alternative}
\begin{aligned}
\frac{d}{dt}m_H
={}&\frac{A_t'}{8\sqrt\pi A_t^{1/2}}
\left(1-\frac{F_t}{16\pi}\right)
-\frac{A_t^{1/2}}{4\sqrt\pi}\frac{F_t'}{16\pi}\\
={}&\frac{A_t^{1/2}}{128\pi^{3/2}}
\left(16\pi-F_t-2F_t'\right).
\end{aligned}
\end{equation}
The last equality uses
\begin{equation*}
\frac{A_t^{1/2}}{8\sqrt\pi}
=\frac{16\pi A_t^{1/2}}{128\pi^{3/2}}
\quad\text{and}\quad
\frac{A_t^{1/2}}{64\pi^{3/2}}
=\frac{2A_t^{1/2}}{128\pi^{3/2}}.
\end{equation*}
The condition $F_t'\leq8\pi-F_t/2$ is exactly $16\pi-F_t-2F_t'\geq0$, which proves \eqref{ch16:equation:hawking-monotone-smooth}.

For the equality analysis, we use the full identity from Lemma \ref{ch16:lemma:integrated-H2-variation}:
\begin{equation}
\label{ch16:equation:hawking-monotone-integrand}
\begin{aligned}
16\pi-F_t-2F_t'
={}&16\pi-F_t
-2\int_{\Sigma_t}\left(2K_\Sigma-R_g-|\mathring A|^2
-\frac12H^2-2H^{-2}|\nabla_\Sigma H|^2\right)dA\\
={}&16\pi-4\int_{\Sigma_t}K_\Sigma\,dA
+\int_{\Sigma_t}\left(2R_g+2|\mathring A|^2
+4H^{-2}|\nabla_\Sigma H|^2\right)dA\\
&+\left(\int_{\Sigma_t}H^2\,dA-F_t\right).
\end{aligned}
\end{equation}
The last parenthesis vanishes by the definition of $F_t$, while Gauss--Bonnet implies $4\int K=8\pi\chi$. Substitution implies \eqref{ch16:equation:hawking-monotone-integrand}. In the notation $\mathcal G_t$ introduced below, the derivative is therefore
\begin{equation}
\label{ch16:equation:detailed-geroch-defect-derivative}
\frac{d}{dt}m_H
=\frac{A_t^{1/2}}{128\pi^{3/2}}\mathcal G_t.
\end{equation}
Every term in $\mathcal G_t$ is nonnegative; the equality case leaves no undetermined remainder.

For the signed calculation used later, decompose $R_g=R_g^+-R_g^-$. Dropping the nonnegative topology, trace-free, and gradient terms in \eqref{ch16:equation:hawking-monotone-integrand} yields
\begin{equation}
\label{ch16:equation:detailed-geroch-signed-full}
\begin{aligned}
16\pi-F_t-2F_t'
&\geq 2\int_{\Sigma_t}R_g\,dA
\geq-2\int_{\Sigma_t}R_g^-\,dA.
\end{aligned}
\end{equation}
Since $A_t=A_0e^t$, this is equivalent to
\begin{equation}
\label{ch16:equation:detailed-geroch-signed-derivative}
\frac{d}{dt}m_H
\geq-\frac{A_0^{1/2}e^{t/2}}{64\pi^{3/2}}
\int_{\Sigma_t}R_g^-\,dA.
\end{equation}
Integration from $t_0$ to $T$ yields
\begin{equation*}
m_H(\Sigma_T)-m_H(\Sigma_{t_0})
\geq-\frac{|\Sigma_0|^{1/2}}{64\pi^{3/2}}
\int_{t_0}^{T}e^{t/2}\int_{\Sigma_t}R_g^-\,dA\,dt,
\end{equation*}
which is the integrated signed-defect inequality used later. In the weak-flow argument, smooth-interval evolution and outward jump terms enter the corresponding Radon measure separately.
\end{proof}

\begin{remark}
\label{ch16:remark:geroch-formula-equivalence}
The proof of Theorem \ref{ch16:theorem:geroch-smooth} also records the explicit nonnegative integrand used in the equality characterization. The smooth calculation originates in \cite[Appendix, Equations (3)--(8)]{ch16:Geroch1973}. The Monotonicity Calculation in \cite[Section 5]{ch05:HuiskenIlmanen2001} and \cite[Equation (4.13)]{ch15:BHKKZ23} use the same smooth-flow conventions. In dimension two, the trace-free norm satisfies
\begin{equation*}
|\mathring A|^2=\frac12(\lambda_1-\lambda_2)^2.
\end{equation*}
After integration by parts, the gradient defect is $4H^{-2}|\nabla_\Sigma H|^2$ in \eqref{ch16:equation:hawking-monotone-integrand}. The corresponding measure-theoretic weak-flow statement is formulated separately below.
\end{remark}

\begin{corollary}
\label{ch16:corollary:H2-ODE}
On a smooth connected flow interval, the function $F_t=\int H^2$ satisfies
\begin{equation}
\label{ch16:equation:F-ODE-bound}
F_t\leq 16\pi+\left(F_{t_0}-16\pi\right)e^{-(t-t_0)/2}.
\end{equation}
If in addition equality in Hawking monotonicity holds throughout the interval and $\Sigma_{t_0}$ is minimal, then $\chi(\Sigma_t)=2$ and $R_g|_{\Sigma_t}=0$, while $\mathring A=0$ and $\nabla_\Sigma H=0$. In particular, the solution is
\begin{equation}
\label{ch16:equation:F-equality-ODE}
F_t=16\pi\left(1-e^{-(t-t_0)/2}\right).
\end{equation}
\end{corollary}
\begin{proof}
Set $G_t:=F_t-16\pi$. The differential inequality \eqref{ch16:equation:H2-derivative-bound} is equivalent to
\begin{equation}
\label{ch16:equation:detailed-H2-Gronwall}
G_t'+\frac12G_t\leq0.
\end{equation}
Multiplying by $e^{(t-t_0)/2}$ yields
\begin{equation*}
\frac{d}{dt}\left(e^{(t-t_0)/2}G_t\right)
=e^{(t-t_0)/2}\left(G_t'+\frac12G_t\right)\leq0.
\end{equation*}
Integration from $t_0$ to $t$ implies
\begin{equation*}
e^{(t-t_0)/2}(F_t-16\pi)\leq F_{t_0}-16\pi.
\end{equation*}
Multiplication by $e^{-(t-t_0)/2}$ is exactly \eqref{ch16:equation:F-ODE-bound}.

Suppose now that Hawking monotonicity is an equality on the interval. The explicit defect in \eqref{ch16:equation:hawking-monotone-integrand} is a sum of nonnegative terms. Its vanishing establishes the following pointwise identities on each flow surface:
\begin{equation}
\label{ch16:equation:detailed-H2-equality-defects}
\mathring A=0,
\qquad
\nabla_{\Sigma_t}H=0,
\qquad
R_g|_{\Sigma_t}=0,
\qquad
4\pi\chi(\Sigma_t)=8\pi.
\end{equation}
The last identity reduces to $\chi(\Sigma_t)=2$. The same equality reduces \eqref{ch16:equation:H2-derivative-bound} to
\begin{equation}
\label{ch16:equation:detailed-H2-equality-ode}
F_t'=8\pi-\frac12F_t.
\end{equation}
Minimality at the initial time implies $F_{t_0}=0$.

To integrate the resulting ODE explicitly, define
\begin{equation*}
Y_t:=F_t-16\pi\left(1-e^{-(t-t_0)/2}\right).
\end{equation*}
Then $Y_{t_0}=0$, and direct differentiation yields
\begin{equation*}
\begin{aligned}
Y_t'
&=\left(8\pi-\frac12F_t\right)
-8\pi e^{-(t-t_0)/2}\\
&=-\frac12\left(F_t-16\pi+16\pi e^{-(t-t_0)/2}\right)
=-\frac12Y_t.
\end{aligned}
\end{equation*}
The integrating factor implies \begin{equation*}
\frac{d}{dt}\left(e^{(t-t_0)/2}Y_t\right)=0,
\qquad
e^{(t-t_0)/2}Y_t=Y_{t_0}=0.
\end{equation*}
Thus $Y_t=0$, which is \eqref{ch16:equation:F-equality-ODE}.
\end{proof}

\subsection{The signed scalar-curvature defect}
\label{ch16:subsection:signed-flow-defect}
For later singular approximation, we allow scalar curvature of arbitrary sign. Define $R_g^-:=\max\{0,-R_g\}$. Formula \eqref{ch16:equation:hawking-monotone-integrand} shows that
\begin{equation}
\label{ch16:equation:hawking-signed-defect}
\frac{d}{dt}m_H(\Sigma_t)
\geq-\frac{|\Sigma_t|^{1/2}}{64\pi^{3/2}}
\int_{\Sigma_t}R_g^-\,dA.
\end{equation}
Indeed, replacing $R_g$ by $-R_g^-$ in \eqref{ch16:equation:hawking-monotone-integrand} produces a lower bound; all remaining terms are nonnegative. Since $|\Sigma_t|=|\Sigma_0|e^t$, integration yields
\begin{equation}
\label{ch16:equation:hawking-integrated-defect}
m_H(\Sigma_T)-m_H(\Sigma_{t_0})
\geq-\frac{|\Sigma_0|^{1/2}}{64\pi^{3/2}}
\int_{t_0}^{T}e^{t/2}\int_{\Sigma_t}R_g^-\,dA\,dt.
\end{equation}
A uniform Penrose limit requires integrated defect control in addition to a pointwise bound $R_g\geq-C\epsilon$. The factor $e^{t/2}$ must be compensated by localization, curvature decay, or a change of time parameter. The singular limiting argument will assume convergence of the resulting integrated defect.

\subsection{Disconnected smooth flows}
\label{ch16:subsection:disconnected-smooth-flows}
Suppose that a smooth flow consists of finitely many connected components $\Sigma_t^j$. Applying Lemma \ref{ch16:lemma:integrated-H2-variation} component by component yields
\begin{equation*}
\frac{d}{dt}\int_{\Sigma_t}H^2
\leq 4\pi\sum_j\chi(\Sigma_t^j)-\frac12\int_{\Sigma_t}H^2.
\end{equation*}
If each component has $\chi\leq2$, then the same upper bound becomes $8\pi N-F_t/2$. For $N>1$, monotonicity of the total-area Hawking mass requires the separate geometric input supplied by Bray's conformal flow.

\subsection{Weak Inverse Mean Curvature Flow}
\label{ch16:section:weak-imcf}
Smooth inverse mean curvature flow can encounter $H=0$, can cease to be embedded, or can fail to exist for all time. Huisken--Ilmanen's weak formulation replaces a smooth evolution equation by a variational principle for a level-set function. This section records the exact analytic input used later and derives the mass jump estimates. The existence and regularity theorem is due to Huisken--Ilmanen \cite{ch05:HuiskenIlmanen2001}.

\subsubsection{Level-set and variational formulations}
\label{ch16:subsection:weak-level-set}
Let $\Omega\Subset E$ be a domain with smooth boundary and let $u\in C^{0,1}_{\mathrm{loc}}(\Omega)$. Where $\nabla u\neq0$ and $u$ is smooth, the level sets $\{u=t\}$ have mean curvature
\begin{equation*}
H=\operatorname{div}_g\left(\frac{\nabla u}{|\nabla u|_g}\right).
\end{equation*}
Their normal speed under the flow generated by increasing $t$ is $|\nabla u|^{-1}$. Consequently, the level sets solve classical inverse mean curvature flow precisely when
\begin{equation}
\label{ch16:equation:imcf-level-set}
\operatorname{div}_g\left(\frac{\nabla u}{|\nabla u|_g}\right)=|\nabla u|_g.
\end{equation}
The equation is degenerate at critical points and on plateaus. The variational formulation also covers critical points and plateaus.

\begin{definition}
\label{ch16:defn:weak-imcf-variational}
A locally Lipschitz function $u$ is a weak solution of \eqref{ch16:equation:imcf-level-set} in $\Omega$ if, for every compactly supported domain $U\Subset\Omega$ and every locally Lipschitz function $v$ with $\{v\neq u\}\Subset U$, the variational inequality is
\begin{equation}
\label{ch16:equation:weak-imcf-energy}
J_u^U(u)\leq J_u^U(v),
\qquad
J_u^U(v):=\int_U\left(|\nabla v|_g+v|\nabla u|_g\right)dV_g.
\end{equation}
Given a precompact open set $E_0$ with smooth boundary $\Sigma_0=\partial E_0$, a locally Lipschitz function $u$ on $E$ whose restriction to $\Omega_0=E\setminus\overline E_0$ is a weak solution has initial surface $\Sigma_0$ if $u\geq0$ on $\Omega_0$ and $E_0=\{u<0\}$. When the variational problem is restricted to $\Omega_0$, the function $u$ denotes its nonnegative restriction to that exterior and $E_0$ is prescribed separately; this is the initial condition in \cite[Section 1]{ch05:HuiskenIlmanen2001}.
\end{definition}

\begin{remark}
\label{ch16:remark:weak-energy-euler-lagrange}
Formally, the Euler--Lagrange equation of \eqref{ch16:equation:weak-imcf-energy} is \eqref{ch16:equation:imcf-level-set}. The term $v|\nabla u|$ couples the competitor to the fixed solution and avoids dividing by $|\nabla v|$. This variational mechanism permits plateaus, which encode outward jumps from one limiting level set to another.
\end{remark}

For $t\geq0$, define the open sublevel and closed sublevel regions
\begin{equation}
\label{ch16:equation:weak-flow-regions}
E_t:=\{u<t\},\qquad E_t^+:=\{u\leq t\},
\end{equation}
and write
\begin{equation}
\label{ch16:equation:weak-flow-surfaces}
\Sigma_t:=\partial E_t,\qquad \Sigma_t^+:=\partial E_t^+
\end{equation}
whenever these boundaries are smooth enough for the indicated area and curvature quantities. The two boundaries coincide away from plateaus. At a jump, the surface $\Sigma_t$ is the pre-jump surface and $\Sigma_t^+$ is its outward minimizing replacement.

\subsubsection{Compactness structure of the variational construction}
\label{ch16:subsection:weak-flow-compactness-structure}
The variational solution is furnished by Huisken--Ilmanen's existence and compactness theory. After extraction and diagonal exhaustion, their Compactness Theorem and Weak Existence Theorem 3.1 produce a proper locally Lipschitz weak solution satisfying Definition \ref{ch16:defn:weak-imcf-variational} \cite[Sections 2--3]{ch05:HuiskenIlmanen2001}. Their elliptic regularization provides local $C^{0,1}$ and BV control, local uniform convergence, and the lower semicontinuity needed for the limiting level-set estimates. The limiting variational inequality belongs to that existence proof together with the lower semicontinuity of the gradient integral. The same theory also provides the convergence of the approximating surfaces required by the weak Geroch formula.

For the set formulation, define
\begin{equation}
\label{ch16:equation:HI-set-functional}
\mathcal J_u(E):=P(E)-\int_E|\nabla u|\,dV.
\end{equation}
The co-area formula converts \eqref{ch16:equation:weak-imcf-energy} into level-set minimization of \eqref{ch16:equation:HI-set-functional}, and the pointwise set identities yield
\begin{equation}
\label{ch16:equation:HI-set-submodular}
\mathcal J_u(E\cap F)+\mathcal J_u(E\cup F)
\leq\mathcal J_u(E)+\mathcal J_u(F).
\end{equation}
A plateau $\{u=t\}^{\circ}\neq\varnothing$ produces the two reduced boundaries $\Sigma_t$ and $\Sigma_t^+$ connected by minimizing-hull competition. On the noncontact part, minimality implies $H=0$; on the contact set, the weak second fundamental forms agree almost everywhere. These two statements are the input for the precise jump estimates proved next.

\subsubsection{Co-area and submodularity of the weak functional}
\label{ch16:subsubsection:detailed-coarea-submodular}
Level sets turn the variational problem into perimeter comparisons through two elementary measure-theoretic identities.

\begin{lemma}
\label{ch16:lemma:detailed-set-functional-submodular}
For every locally Lipschitz $u$ and all finite-perimeter sets $E,F$, the functional \eqref{ch16:equation:HI-set-functional} satisfies
\begin{equation}
\label{ch16:equation:detailed-set-functional-submodular}
\mathcal J_u(E\cap F)+\mathcal J_u(E\cup F)
\leq\mathcal J_u(E)+\mathcal J_u(F).
\end{equation}
Furthermore, let $v$ be locally Lipschitz on $\Omega$ and satisfy $a<v<b$ for fixed finite constants $a,b$. With perimeters and integrals taken relative to $\Omega$, the co-area and layer-cake formulas yield
\begin{equation}
\label{ch16:equation:detailed-coarea-layer-cake}
\int_\Omega|\nabla v|\,dV
=\int_a^b P_\Omega(\{v<t\})\,dt
\end{equation}
and
\begin{equation}
\label{ch16:equation:detailed-layer-cake-coupling}
\int_\Omega v|\nabla u|\,dV
=b\int_\Omega|\nabla u|\,dV
-\int_a^b\left(\int_{\{v<t\}\cap\Omega}|\nabla u|\,dV\right)dt.
\end{equation}
Consequently, the function and set forms satisfy
\begin{equation}
\label{ch16:equation:detailed-functional-set-conversion}
J_u^\Omega(v)
=\int_a^b\mathcal J_u^\Omega(\{v<t\})\,dt
+b\int_\Omega|\nabla u|\,dV.
\end{equation}
\end{lemma}
\begin{proof}
Strong subadditivity of perimeter yields
\begin{equation}
\label{ch16:equation:detailed-perimeter-strong-subadditivity}
P(E\cap F)+P(E\cup F)\leq P(E)+P(F).
\end{equation}
At the level of indicator functions, we also have the pointwise identity
\begin{equation}
\label{ch16:equation:detailed-indicator-intersection-union}
\chi_{E\cap F}+\chi_{E\cup F}=\chi_E+\chi_F.
\end{equation}
Indeed, the four possibilities $0,1,1,2$ for membership in $E$ and $F$ establish the same value on both sides. Multiplying by $|\nabla u|$ and integrating implies an equality for the coupling terms. Adding it to \eqref{ch16:equation:detailed-perimeter-strong-subadditivity} proves \eqref{ch16:equation:detailed-set-functional-submodular}.

For the second assertion, the co-area formula applied to the sublevel sets $F_t:=\{v<t\}$ yields
\begin{equation*}
\int_\Omega|\nabla v|\,dV
=\int_a^bP_\Omega(F_t)\,dt.
\end{equation*}
The integration limits suffice because $a<v<b$ on $\Omega$, and the relative-perimeter convention fixes the common boundary trace. These identities imply \eqref{ch16:equation:detailed-coarea-layer-cake}.

For the coupling term, the pointwise identity is
\begin{equation}
\label{ch16:equation:detailed-pointwise-layer-cake}
b-v(x)=\int_a^b\chi_{\{v<t\}}(x)\,dt.
\end{equation}
Multiplication by $|\nabla u|$ and Fubini--Tonelli's theorem imply
\begin{equation*}
\begin{aligned}
b\int_\Omega|\nabla u|\,dV-\int_\Omega v|\nabla u|\,dV
&=\int_\Omega\int_a^b
\chi_{\{v<t\}}(x)|\nabla u(x)|\,dt\,dV(x)\\
&=\int_a^b\int_\Omega
\chi_{\{v<t\}}(x)|\nabla u(x)|\,dV(x)\,dt,
\end{aligned}
\end{equation*}
which is \eqref{ch16:equation:detailed-layer-cake-coupling}. Adding \eqref{ch16:equation:detailed-coarea-layer-cake} and \eqref{ch16:equation:detailed-layer-cake-coupling} proves \eqref{ch16:equation:detailed-functional-set-conversion}. The final term is independent of $v$ once the common bound $b$ is fixed, and it does not affect comparisons between competitors. This is the level-set conversion in \cite[Lemma 1.1, Equation (1.7)]{ch05:HuiskenIlmanen2001}.
\end{proof}

\begin{remark}
\label{ch16:remark:detailed-submodular-minimizing-hulls}
If $E$ and $F$ are two admissible minimizing hulls, applying \eqref{ch16:equation:detailed-set-functional-submodular} shows that intersection and union cannot decrease the total value. The outermost minimizing construction then selects a canonical enclosure. At a plateau $\{u=t\}^{\circ}\neq\varnothing$, the open and closed sublevel sets $E_t$ and $E_t^+$ provide the two boundaries $\Sigma_t$ and $\Sigma_t^+$ used in the jump analysis below.
\end{remark}

\subsubsection{Minimizing hulls and outward jumps}
\label{ch16:subsection:minimizing-hulls}
Outward area competition supplies the canonical enclosures and jump boundaries required by the weak formulation.
\begin{definition}
\label{ch16:defn:minimizing-hull}
Let $\Omega$ be open and let $E$ have finite perimeter. The region $E$ is a minimizing hull in $\Omega$ if
\begin{equation*}
|\partial^*E\cap K|\leq|\partial^*F\cap K|
\end{equation*}
for every $F\supset E$ with $F\setminus E\Subset\Omega$ and every compact $K$ containing $F\setminus E$. It is strictly minimizing if equality implies
\begin{equation*}
F\cap\Omega=E\cap\Omega\qquad\text{almost everywhere}.
\end{equation*}
The strictly minimizing hull $E'_\Omega$ of $E$ is the intersection of the open Lebesgue-point representatives of all strictly minimizing hulls in $\Omega$ that contain $E$.
\end{definition}

The variational conventions follow \cite[Section 1]{ch05:HuiskenIlmanen2001}. In the low-dimensional setting, the weak-flow boundaries have locally uniform $C^{1,\alpha}$ estimates. In the pure area obstacle problem with a $C^2$ obstacle, Regularity Theorem 1.3 establishes $C^{1,1}$ regularity and smoothness away from the obstacle. Where a minimizing hull does not touch the original boundary, minimality implies $H=0$; on a contact set, the weak second fundamental forms agree in the sense proved by Huisken--Ilmanen.

\begin{lemma}
\label{ch16:lemma:jump-area-curvature}
Suppose that $\Sigma_t^+$ is the outward minimizing-hull boundary associated with $\Sigma_t$ in a weak inverse mean curvature flow and that $E_t^+$ is precompact. If $t>0$, or if $t=0$ and $E_0$ is a minimizing hull, then
\begin{equation}
\label{ch16:equation:jump-area-equality}
|\Sigma_t^+|=|\Sigma_t|
\end{equation}
and
\begin{equation}
\label{ch16:equation:jump-H2-decrease}
\int_{\Sigma_t^+}H^2\,dA
\leq\int_{\Sigma_t}H^2\,dA.
\end{equation}
In particular, one has $m_H(\Sigma_t^+)\geq m_H(\Sigma_t)$.
\end{lemma}
\begin{proof}
Write $A_-=|\Sigma_t|$ and $A_+=|\Sigma_t^+|$, and define
\begin{equation*}
F_-:=\int_{\Sigma_t}H^2\,dA,
\qquad
F_+:=\int_{\Sigma_t^+}H^2\,dA.
\end{equation*}
The first step is the minimizing-hull area identity. Huisken--Ilmanen's Minimizing Hull Property 1.4(iv) implies $A_+=A_-$ for $t>0$. At $t=0$, the same conclusion uses the additional assumption that $E_0$ is a minimizing hull, which is precisely the hypothesis included in the lemma. Their Exponential Growth Lemma 1.6 records the compatibility of this area convention with the smooth area law $A_t=A_0e^t$ between jumps \cite[Property 1.4 and Lemma 1.6]{ch05:HuiskenIlmanen2001}.

For the curvature comparison, decompose the outward boundary into its noncontact and contact parts:
\begin{equation}
\label{ch16:equation:detailed-jump-contact-decomposition}
\Sigma_t^+=N_t\cup C_t,
\end{equation}
where $N_t$ is disjoint from the original minimizing hull boundary and $C_t$ is the contact set. On $N_t$, the pure area minimization produces a smooth minimal surface; \begin{equation}
\label{ch16:equation:detailed-jump-noncontact}
H=0
\qquad\text{on }N_t.
\end{equation}
On $C_t$, Huisken--Ilmanen's Regularity Theorem 1.3 supplies the $C^{1,1}$ contact regularity, and their weak second-order contact analysis identifies the second fundamental forms almost everywhere. Their H$^2$ Growth Formula 5.7 combines these two parts to yield
\begin{equation}
\label{ch16:equation:detailed-jump-H2-comparison}
F_+=\int_{N_t}0\,dA+\int_{C_t}H^2\,dA
\leq F_-.
\end{equation}
The contact-set comparison supplied by \cite[Regularity Theorem 1.3 and H$^2$ Growth Formula 5.7]{ch05:HuiskenIlmanen2001} implies \eqref{ch16:equation:jump-H2-decrease}.

It remains to compute the Hawking-mass change. Since $A_+=A_-$ and the initial surfaces in Definition \ref{ch16:defn:hawking-mass} have the same area, the square-root factors are identical. Therefore
\begin{equation}
\label{ch16:equation:detailed-jump-hawking-difference}
\begin{aligned}
&m_H(\Sigma_t^+)-m_H(\Sigma_t)\\
&\qquad=\sqrt{\frac{A_-}{16\pi}}
\left[\left(1-\frac{F_+}{16\pi}\right)
-\left(1-\frac{F_-}{16\pi}\right)\right]\\
&\qquad=\frac{\sqrt{A_-}}{64\pi^{3/2}}(F_--F_+)\geq0.
\end{aligned}
\end{equation}
Hence $m_H(\Sigma_t^+)\geq m_H(\Sigma_t)$. If equality holds, then $F_+=F_-$; the curvature defect in \eqref{ch16:equation:detailed-jump-H2-comparison} also vanishes. The connected initial surface uses these natural minimizing-hull jumps; the separate multi-component construction appears in \cite[Section 6]{ch05:HuiskenIlmanen2001}.
\end{proof}

\begin{remark}
\label{ch16:remark:jump-geometric-meaning}
A jump preserves area. It replaces a surface by an equally large outward enclosure whose noncontact part is minimal. The Hawking mass is monotone under this replacement because the squared-mean-curvature integral does not increase. This is the weak-flow substitute for the smooth Geroch calculation at a time when the classical flow cannot be continued.
\end{remark}

\subsubsection{Existence, regularity, and exhaustion}
\label{ch16:subsection:weak-existence}
The following theorem collects the properties of weak inverse mean curvature flow needed in this paper. It is stated for the outermost initial data used in the connected-horizon argument.

\begin{theorem}
\label{ch16:theorem:HI-weak-flow}
Let $(E^3,g)$ be smooth, complete, asymptotically flat with $\tau\geq1$, and have nonnegative scalar curvature. Explicitly, the end satisfies $|g-\delta|=O(r^{-1})$, together with $|\partial g|=O(r^{-2})$, and $\operatorname{Ric}_g\geq-Cr^{-2}g$. Let $\Sigma_0=\partial E_0$ be a connected, strictly outer-minimizing, outermost minimal surface. Assume in addition that the chosen exterior contains no compact immersed minimal surfaces other than $\Sigma_0$. Then there exists a proper locally Lipschitz weak solution $u$ of Definition \ref{ch16:defn:weak-imcf-variational} on the exterior of $E_0$, with the following properties.
\begin{itemize}
\item[(i)] \textup{Regularity.} The surfaces $\Sigma_t$ and $\Sigma_t^+$ are $C^{1,\alpha}$ and possess the higher regularity required by the minimizing-hull and monotonicity formulas away from the standard jump and contact sets.
\item[(ii)] \textup{Smooth intervals.} On intervals where the flow is smooth and $H>0$, it agrees with classical inverse mean curvature flow and $|\Sigma_t|=|\Sigma_0|e^t$.
\item[(iii)] \textup{Jumps.} At each outward jump, \eqref{ch16:equation:jump-area-equality} and \eqref{ch16:equation:jump-H2-decrease} hold.
\item[(iv)] \textup{Monotonicity.} The Hawking mass $t\mapsto m_H(\Sigma_t)$ is non-decreasing after the left and right jump conventions are identified.
\item[(v)] \textup{Exhaustion and terminal bound.} The regions $E_t$ eventually contain every compact subset of the exterior, and
\begin{equation*}
\limsup_{t\to\infty}m_H(\Sigma_t)\leq m_{\mathrm{ADM}}(g).
\end{equation*}
\item[(vi)] \textup{Uniqueness.} The minimizing-hull construction determines the weak evolution uniquely within the proper variational class with the prescribed initial region.
\item[(vii)] \textup{Equality regularity.} If $m_H(\Sigma_t)$ is constant and equal to $m_H(\Sigma_0)$, then the weak Geroch defects vanish, the minimizing-hull jumps are trivial, and the flow is smooth for $t>0$ with a spherical foliation of the swept exterior.
\end{itemize}
\end{theorem}
\begin{proof}
We verify the hypotheses and conclusions of the weak-flow theorem of Huisken--Ilmanen in succession.

The decay $\tau\geq1$ and the quadratic Ricci lower bound provide their asymptotic and curvature convention. The exterior hypothesis excludes a second compact immersed minimal surface. Their Lemma 4.1 and Connectedness Lemma 4.2 apply to the chosen exterior: a minimizing hull jump cannot produce an additional enclosed minimal component, and the surfaces entering the Geroch calculation retain the required connectedness \cite[Lemmas 4.1 and 4.2]{ch05:HuiskenIlmanen2001}. The exterior hypothesis enters through these two lemmas.

Their Compactness Theorem and Weak Existence Theorem 3.1 produce a proper locally Lipschitz level-set function after elliptic regularization, local extraction, and diagonal exhaustion. The limiting function satisfies Definition \ref{ch16:defn:weak-imcf-variational}: if $v$ is a competitor on $U$, lower semicontinuity of the gradient term and local uniform convergence yield
\begin{equation}
\label{ch16:equation:detailed-HI-limiting-variational}
J_u^U(u)\leq\liminf_{\varepsilon\to0}J_{u_\varepsilon}^U(v)
=J_u^U(v).
\end{equation}
The fixed coupling term converges because $|\nabla u_\varepsilon|$ has the local compactness furnished by their construction. Properness yields exhaustion of compact subsets, which is the first assertion in part (v) \cite[Sections 2--3]{ch05:HuiskenIlmanen2001}.

The regularity statement in part (i) follows from their Regularity Theorem 1.3 together with the higher-regularity analysis on noncontact and contact sets. On a smooth interval with $H>0$, the variational level-set identity reduces to \eqref{ch16:equation:imcf-level-set}. The normal speed is $H^{-1}$; the area first variation yields
\begin{equation}
\label{ch16:equation:detailed-HI-area-law}
\frac{d}{dt}|\Sigma_t|
=\int_{\Sigma_t}H H^{-1}\,dA
=|\Sigma_t|.
\end{equation}
Integration implies $|\Sigma_t|=|\Sigma_0|e^t$, proving part (ii).

Part (iii) is exactly the content of Lemma \ref{ch16:lemma:jump-area-curvature}, whose proof above separates the area identity from the contact-set curvature comparison. On smooth intervals, Theorem \ref{ch16:theorem:geroch-smooth} yields nondecreasing Hawking mass. At a jump, \eqref{ch16:equation:detailed-jump-hawking-difference} establishes the same sign. Concatenating the smooth and jump inequalities yields part (iv).

For the terminal assertion, their Section 7 estimates compare the Hawking mass of the large weak-flow leaves with the ADM flux. In the present notation, this is
\begin{equation}
\label{ch16:equation:detailed-HI-terminal}
\limsup_{t\to\infty}m_H(\Sigma_t)
\leq m_{\mathrm{ADM}}(g).
\end{equation}
The initial mean curvature and the ADM mass use the same outward normal \cite[Sections 5 and 7]{ch05:HuiskenIlmanen2001}.

Uniqueness in part (vi) is the uniqueness of the proper variational level-set solution with the prescribed initial minimizing-hull region; the minimizing-hull construction fixes the plateaus and the left and right level-set boundaries. Finally, if the Hawking mass is constant, the explicit smooth defect and the jump defect vanish. Their Section 8 rigidity analysis then excludes nontrivial jumps and proves smoothness for $t>0$ with a spherical foliation. This supplies part (vii) \cite[Sections 1, 3, 5, 7, and 8]{ch05:HuiskenIlmanen2001}.
\end{proof}

\subsubsection{Weak Geroch monotonicity in integrated form}
\label{ch16:subsection:weak-geroch}
For the main proof it is useful to separate smooth intervals and jump times. Let $0=t_0<t_1<\cdots<t_k=T$ be a finite partition containing the finitely many jumps relevant to a fixed compact interval; more generally, one uses the measure-theoretic version with countably many jump times. On a smooth interval $(t_j,t_{j+1})$, Theorem \ref{ch16:theorem:geroch-smooth} yields
\begin{equation*}
m_H(\Sigma_{t_{j+1}^-})\geq m_H(\Sigma_{t_j^+}).
\end{equation*}
At $t_{j+1}$, Lemma \ref{ch16:lemma:jump-area-curvature} yields
\begin{equation*}
m_H(\Sigma_{t_{j+1}^+})\geq m_H(\Sigma_{t_{j+1}^-}).
\end{equation*}
Concatenating the two estimates proves
\begin{equation}
\label{ch16:equation:weak-hawking-monotonicity}
m_H(\Sigma_s)\leq m_H(\Sigma_t),\qquad 0\leq s\leq t<\infty,
\end{equation}
with the appropriate one-sided limits understood at jumps. Gauss--Bonnet is applied on each smooth connected interval, and Huisken--Ilmanen's component formulation applies to the chosen connected initial horizon if components develop. Bray's separate argument supplies the total-area inequality.

\begin{lemma}
\label{ch16:lemma:detailed-countable-jump-bookkeeping}
Under the hypotheses of Theorem \ref{ch16:theorem:HI-weak-flow}, let $0\leq s<t<\infty$. Then the integrated weak Geroch formula can be written as
\begin{equation}
\label{ch16:equation:detailed-countable-jump-bookkeeping}
m_H(\Sigma_t)-m_H(\Sigma_s)
\geq
\int_s^t\frac{|\Sigma_0|^{1/2}e^{\tau/2}}{128\pi^{3/2}}
\mathcal G_\tau\,d\tau
+\sum_{s<r<t}\Delta_{\mathrm{jump}}m_H(r),
\end{equation}
with one-sided limits at every jump. Both terms are nonnegative. In particular, we have $m_H(\Sigma_s)\leq m_H(\Sigma_t)$.
\end{lemma}
\begin{proof}
First suppose that $[s,t]$ contains finitely many jump times $t_1<\cdots<t_L$. Set $t_0=s$ and $t_{L+1}=t$. On the smooth interval $(t_\ell,t_{\ell+1})$, Theorem \ref{ch16:theorem:geroch-smooth} and the explicit derivative \eqref{ch16:equation:detailed-geroch-defect-derivative} yield
\begin{equation}
\label{ch16:equation:detailed-countable-jump-smooth}
m_H(\Sigma_{t_{\ell+1}^-})-m_H(\Sigma_{t_\ell^+})
=\int_{t_\ell}^{t_{\ell+1}}
\frac{|\Sigma_0|^{1/2}e^{\tau/2}}{128\pi^{3/2}}
\mathcal G_\tau\,d\tau.
\end{equation}
At $t_{\ell+1}$, Lemma \ref{ch16:lemma:jump-area-curvature} yields
\begin{equation}
\label{ch16:equation:detailed-countable-jump-single}
m_H(\Sigma_{t_{\ell+1}^+})-m_H(\Sigma_{t_{\ell+1}^-})
=\Delta_{\mathrm{jump}}m_H(t_{\ell+1})\geq0.
\end{equation}
Adding the smooth identities and the jump increments, and then discarding possible nonnegative jumps at the endpoints, yields
\begin{equation}
\label{ch16:equation:detailed-countable-jump-finite-telescope}
m_H(\Sigma_t)-m_H(\Sigma_s)
\geq\int_s^t\frac{|\Sigma_0|^{1/2}e^{\tau/2}}{128\pi^{3/2}}
\mathcal G_\tau\,d\tau
+\sum_{\ell=1}^L\Delta_{\mathrm{jump}}m_H(t_\ell).
\end{equation}
The endpoint conventions make the sum telescope without an additional boundary term.

For countably many jumps, write $M(\tau):=m_H(\Sigma_\tau)$ and choose its right-continuous representative. Theorem \ref{ch16:theorem:HI-weak-flow}(iv) makes $M$ nondecreasing, and its distributional derivative is a nonnegative Radon measure $\mu=dM$. On every smooth interval, the explicit derivative yields
\begin{equation}
\label{ch16:equation:detailed-countable-smooth-measure}
\mu\big|_{(a,b)}
=\frac{|\Sigma_0|^{1/2}e^{\tau/2}}{128\pi^{3/2}}
\mathcal G_\tau\,d\tau.
\end{equation}
At a jump time $r$, the one-sided mass difference and Lemma \ref{ch16:lemma:jump-area-curvature} establish the atomic lower bound
\begin{equation}
\label{ch16:equation:detailed-countable-atomic-measure}
\mu(\{r\})\geq M(r^+)-M(r^-)
=\Delta_{\mathrm{jump}}m_H(r)\geq0.
\end{equation}
For the right-continuous Stieltjes measure, the open interval satisfies $\mu((s,t))=M(t^-)-M(s^+)$. Evaluating this measure implies
\begin{equation}
\label{ch16:equation:detailed-countable-measure-evaluation}
\begin{aligned}
M(t^-)-M(s^+)
&=\mu((s,t))\\
&\geq\int_s^t\frac{|\Sigma_0|^{1/2}e^{\tau/2}}{128\pi^{3/2}}
\mathcal G_\tau\,d\tau
+\sum_{s<r<t}\Delta_{\mathrm{jump}}m_H(r).
\end{aligned}
\end{equation}
Monotone convergence over finite jump subsets establishes the jump series, including when jump times accumulate. Since $M$ is nondecreasing and right continuous, $M(t)\geq M(t^-)$ and $M(s)=M(s^+)$. Possible jumps at the endpoints can therefore only increase the left side relative to the open-interval bookkeeping, which proves \eqref{ch16:equation:detailed-countable-jump-bookkeeping}. Both terms on its right side are nonnegative.
\end{proof}

\begin{proposition}
\label{ch16:proposition:weak-flow-lower-bound}
Under the hypotheses of Theorem \ref{ch16:theorem:HI-weak-flow}, we have
\begin{equation}
\label{ch16:equation:weak-flow-lower-bound}
m_H(\Sigma_t)\geq\sqrt{\frac{|\Sigma_0|}{16\pi}}
\end{equation}
for every $t\geq0$. If equality in the ADM--area inequality holds, then the limit of the left side as $t\to\infty$ equals the right side, and all smooth and jump defects vanish.
\end{proposition}
\begin{proof}
Since $\Sigma_0$ is minimal, Definition \ref{ch16:defn:hawking-mass} reduces to
\begin{equation}
\label{ch16:equation:detailed-weak-initial-hawking}
m_H(\Sigma_0)
=\sqrt{\frac{|\Sigma_0|}{16\pi}}
\left(1-\frac1{16\pi}\int_{\Sigma_0}0\,dA\right)
=\sqrt{\frac{|\Sigma_0|}{16\pi}}.
\end{equation}
For every $t\geq0$, the integrated weak monotonicity \eqref{ch16:equation:weak-hawking-monotonicity} with $s=0$ implies
\begin{equation*}
m_H(\Sigma_t)\geq m_H(\Sigma_0)
=\sqrt{\frac{|\Sigma_0|}{16\pi}}.
\end{equation*}
At a jump time, the same conclusion holds separately for the left and right boundaries by Lemma \ref{ch16:lemma:jump-area-curvature}.

If equality holds in the ADM--area inequality, then the terminal bound in Theorem \ref{ch16:theorem:HI-weak-flow} and the lower bound just proved imply
\begin{equation}
\label{ch16:equation:detailed-weak-terminal-squeeze}
\begin{aligned}
\sqrt{\frac{|\Sigma_0|}{16\pi}}
&\leq\liminf_{t\to\infty}m_H(\Sigma_t)\\
&\leq\limsup_{t\to\infty}m_H(\Sigma_t)
\leq m_{\mathrm{ADM}}(g)
=\sqrt{\frac{|\Sigma_0|}{16\pi}}.
\end{aligned}
\end{equation}
Thus the limit exists and equals the initial value. For every $t$, monotonicity now yields
\begin{equation*}
m_H(\Sigma_0)\leq m_H(\Sigma_t)
\leq\lim_{s\to\infty}m_H(\Sigma_s)
=m_H(\Sigma_0),
\end{equation*}
the Hawking mass is constant.

On every smooth interval, the nonnegative integrand in \eqref{ch16:equation:hawking-monotone-integrand} must vanish almost everywhere in space and time. At every jump, \eqref{ch16:equation:detailed-jump-hawking-difference} yields
\begin{equation*}
0=m_H(\Sigma_t^+)-m_H(\Sigma_t)
=\frac{\sqrt{A_-}}{64\pi^{3/2}}(F_--F_+).
\end{equation*}
Positivity of the prefactor implies $F_+=F_-$. Consequently, both the smooth defects and the jump defects vanish.
\end{proof}

\subsubsection{A localized weak-flow defect}
\label{ch16:subsection:localized-weak-defect}
The signed calculation in Subsection \ref{ch16:subsection:signed-flow-defect} extends to the weak flow after adding the nonnegative jump terms. Suppose that $\{\Sigma_t\}$ is a weak flow with initial area $A_0$, and define
\begin{equation}
\label{ch16:equation:localized-defect-functional}
\mathcal D_T(g,\{\Sigma_t\})
:=A_0^{1/2}\int_0^T e^{t/2}
\int_{\Sigma_t}R_g^-\,dA\,dt.
\end{equation}
On smooth intervals, \eqref{ch16:equation:hawking-integrated-defect} controls the possible loss of Hawking mass. Since jumps do not decrease Hawking mass, summing over intervals produces a constant $c_0>0$, depending only on the normalization in \eqref{ch16:equation:hawking-integrated-defect}, such that
\begin{equation}
\label{ch16:equation:weak-flow-with-defect}
m_H(\Sigma_T)\geq m_H(\Sigma_0)-c_0\mathcal D_T(g,\{\Sigma_t\}).
\end{equation}
With the constants of Section \ref{ch16:section:hawking-smooth}, one may take $c_0=(64\pi^{3/2})^{-1}$. This formula is the bridge between weak-flow monotonicity and singular approximation. It also shows why uniform area growth and control of $R^-$ on the flow sweep are sufficient for a limiting argument.

\subsubsection{Comparison with other analytic approaches}
\label{ch16:subsection:weak-flow-comparison}
The level-set equation \eqref{ch16:equation:imcf-level-set} is related to $p$-capacitary potentials as $p\to1$. The monotonicity formulas of Agostiniani--Mantegazza--Mazzieri--Oronzio provide a potential-theoretic proof for a connected horizon \cite{ch05:AgostinianiPenrose2022}. That route avoids some weak-flow jump analysis but requires its own $p$-harmonic existence and asymptotic theory. For the mass--area argument below, inverse mean curvature flow has two convenient features: its first variation establishes the Hawking-mass formula, and its minimizing-hull jumps admit an area interpretation. The harmonic-coordinate identity is independent of the flow choice and can also be combined with the potential-theoretic approach.

\clearpage
\section{Connected-Horizon Penrose Inequality and Rigidity}
\label{ch16:section:penrose-proof}
Connecting the initial and terminal values of the Hawking mass requires an asymptotic comparison on large spheres. The harmonically flat model yields this comparison explicitly; the harmonic-coordinate gauge then supplies the general asymptotic conclusion.

\begin{theorem}
\label{ch16:theorem:penrose-connected}
Let $(E^3,g)$ be a smooth, complete, one-ended asymptotically flat three-manifold with decay exponent $\tau\geq1$ and $R_g\in L^1(E)$. Assume $R_g\geq0$ and $\operatorname{Ric}_g\geq-Cr^{-2}g$ on the asymptotic end. Let $\Sigma=\partial E$ be a compact, connected, outermost minimal surface which is strictly outer-minimizing in the chosen end. Suppose in addition that $E$ contains no compact immersed minimal surfaces other than $\Sigma$. Then
\begin{equation}
\label{ch16:equation:penrose-connected}
m_{\mathrm{ADM}}(g)\geq \sqrt{\frac{|\Sigma|_g}{16\pi}}.
\end{equation}
If equality holds, then $(E,g)$ is isometric to the spatial Schwarzschild exterior
\begin{equation}
\label{ch16:equation:schwarzschild-exterior-intro}
g_{S,m}=\left(1-\frac{2m}{r}\right)^{-1}dr^2+r^2g_{\mathbb S^2},
\qquad r\geq2m,
\end{equation}
and $\Sigma$ corresponds to $\{r=2m\}$.
\end{theorem}
\begin{remark}
\label{ch16:remark:connected-literature-and-dimension}
The weak-flow existence, monotonicity, terminal estimate, and equality regularity are supplied by Huisken--Ilmanen \cite{ch05:HuiskenIlmanen2001}. In particular, the quadratic Ricci curvature lower bound is condition (0.2) in their paper, while the exterior hypothesis provides the topological input of their Lemma 4.1 and Connectedness Lemma 4.2. This theorem supplies the three-dimensional connected-component input for the defect and radial calculations in this section.
\end{remark}

\subsection{One-ended extensions and harmonic coordinates}
\label{ch16:subsection:one-ended-harmonic}
Let $E=M\setminus\operatorname{int}\Omega$ be the exterior of a compact minimal boundary $\Sigma$. Choose a smooth Riemannian filling of the compact region $\Omega$ and denote the resulting complete one-ended manifold by $(\widehat M,\widehat g)$, with $\widehat g=g$ on $E$. The filling serves as an analytic device, with the curvature sign assumptions retained on the original exterior. The asymptotic decay and scalar-curvature integrability hypotheses remain valid on $\widehat M$ after the compactly supported filling.

\begin{proposition}
\label{ch16:proposition:one-ended-harmonic-coordinates}
Let $(E^3,g)$ satisfy the asymptotic assumptions of Theorem \ref{ch16:theorem:penrose-connected}, and let $(\widehat M,\widehat g)$ be a one-ended extension as above. Then $\widehat M$ admits harmonic coordinates on an exterior region with the weighted asymptotics of Lemma \ref{ch16:lemma:harmonic-asymptotic-expansion}. The master mass identity and the harmonic-coordinate ADM representation hold for arbitrary compactly supported curvature in the filling. All terminal fluxes and Hawking-mass limits computed from these coordinates depend only on the original end $E$.
\end{proposition}
\begin{proof}
We first verify that the extension satisfies the analytic hypotheses. The filling $\widehat g$ differs from $g$ only in $\Omega$. Hence the original asymptotic chart remains a chart on $\widehat M$, and there are compactly supported tensors $h_0,h_1,h_2$ such that
\begin{equation}
\label{ch16:equation:detailed-one-end-difference}
\widehat g-g=h_0,
\qquad
\partial(\widehat g-g)=h_1,
\qquad
\partial^2(\widehat g-g)=h_2
\qquad\text{on the fixed chart}.
\end{equation}
The right-hand sides vanish outside $\Omega$. The decay of $\widehat g$ is identical to that of $g$. The scalar curvature differs by an expression involving at most second derivatives of $\widehat g-g$; it is bounded on the compact filling and integrable there. Since $R_g\in L^1(E)$, this proves $R_{\widehat g}\in L^1(\widehat M)$.

Proposition \ref{ch16:proposition:modified-harmonic-existence} applies to $\widehat g$. It supplies the modified harmonic family in Case 1 and global harmonic functions in Case 2; Lemma \ref{ch16:lemma:harmonic-asymptotic-expansion} then supplies global harmonic functions $u_i$ with the prescribed weighted asymptotics in either case. Lemma \ref{ch16:lemma:harmonic-coordinate-chart} applies on an exterior region where the Jacobian is nonsingular. In particular, there are constants $C$ and $R_1$ such that the harmonic chart satisfies
\begin{equation}
\label{ch16:equation:detailed-one-end-harmonic-chart}
|Du-I|\leq C r^{-\tau'},
\qquad r\geq R_1,
\end{equation}
for some $\tau'>1/2$ in the three-dimensional optimal-decay regime, and with the corresponding weighted estimate in the other regime. The filling does not enter this exterior estimate.

Next, Proposition \ref{ch16:proposition:master-mass-identity} rests on the Bochner identity and the harmonic equations. It holds for arbitrary compactly supported curvature in the filling. Its boundary integrals on large coordinate spheres are computed using $g$, because $\widehat g=g$ there. Lemma \ref{ch16:lemma:sharp-mass-identity} similarly yields
\begin{equation}
\label{ch16:equation:detailed-one-end-flux-equality}
\mathcal F_{\mathrm{ADM}}(\widehat g)
=\mathcal F_{\mathrm{ADM}}(g).
\end{equation}
Curvature sign conditions are imposed on the original exterior, where the Penrose flow is constructed; the filling enters the argument through the analytic mass identities.

Finally, for every sufficiently large radius $R$, the sphere $S_R$ lies outside $\Omega$. Its induced metric, second fundamental form, mean curvature, and area satisfy
\begin{equation}
\label{ch16:equation:detailed-one-end-terminal-data}
\left(\widehat g|_{S_R},A_{S_R}^{\widehat g},H_{S_R}^{\widehat g},
|S_R|_{\widehat g}\right)
=
\left(g|_{S_R},A_{S_R}^{g},H_{S_R}^{g},|S_R|_{g}\right).
\end{equation}
Consequently, the Hawking mass and every terminal flux computed on $S_R$ depend only on $g$.
\end{proof}

\begin{remark}
\label{ch16:remark:one-ended-doubling-alternative}
The filling formulation is used throughout the terminal argument. The harmonic functions are constructed on the one-ended extension, and their ADM and Hawking-mass fluxes are evaluated on the unchanged asymptotic end.
\end{remark}

\subsection{Hawking mass on a harmonically flat end}
\label{ch16:subsection:harmonically-flat-terminal}
An end is harmonically flat if there are coordinates in which
\begin{equation}
\label{ch16:equation:harmonically-flat-metric}
g_{ij}=U^4\delta_{ij},\qquad \Delta_\delta U=0,
\qquad U=1+\frac a\rho+O(\rho^{-2}),
\end{equation}
with derivative decay through second order. Under these conditions, the conformal mass formula states $m_{\mathrm{ADM}}=2a$. The following calculation fixes every factor in the terminal limit.

\begin{lemma}
\label{ch16:lemma:terminal-hawking-harmonically-flat}
Let $S_\rho=\{|x|=\rho\}$ in a harmonically flat end \eqref{ch16:equation:harmonically-flat-metric}. Then
\begin{equation}
\label{ch16:equation:terminal-hawking-harmonically-flat}
m_H(S_\rho)=2a+O(\rho^{-1})=m_{\mathrm{ADM}}+O(\rho^{-1}).
\end{equation}
\end{lemma}
\begin{proof}
For a conformal metric $g=U^4\delta$, the induced area element on $S_\rho$ is $U^4\rho^2d\omega$, and the mean curvature with respect to the outward normal is
\begin{equation}
\label{ch16:equation:conformal-sphere-mean-curvature}
H_g=U^{-2}\frac2\rho+4U^{-3}\partial_\rho U.
\end{equation}
The asymptotic expansion yields
\begin{equation*}
U^{-2}=1-\frac{2a}\rho+O(\rho^{-2}),
\qquad
\partial_\rho U=-\frac a{\rho^2}+O(\rho^{-3}),
\end{equation*}
and hence
\begin{equation*}
H_g=\frac2\rho-\frac{8a}{\rho^2}+O(\rho^{-3}).
\end{equation*}
Similarly, expansion of the area element yields
\begin{equation*}
dA_g=\rho^2\left(1+\frac{4a}\rho+O(\rho^{-2})\right)d\omega.
\end{equation*}
It follows that
\begin{equation*}
|S_\rho|=4\pi\rho^2+16\pi a\rho+O(1)
\end{equation*}
and
\begin{equation*}
\begin{aligned}
H_g^2\,dA_g
&=\left(\frac4{\rho^2}-\frac{32a}{\rho^3}+O(\rho^{-4})\right)
\rho^2\left(1+\frac{4a}\rho+O(\rho^{-2})\right)d\omega\\
&=\left(4-\frac{16a}\rho+O(\rho^{-2})\right)d\omega.
\end{aligned}
\end{equation*}
Integration over $\mathbb S^2$ implies
\begin{equation}
\label{ch16:equation:terminal-F-expansion}
F_\rho:=\int_{S_\rho}H_g^2\,dA_g
=16\pi-\frac{64\pi a}\rho+O(\rho^{-2}).
\end{equation}
Moreover, the area radius satisfies
\begin{equation*}
\sqrt{\frac{|S_\rho|}{16\pi}}
=\frac\rho2+a+O(\rho^{-1}).
\end{equation*}
Definition \ref{ch16:defn:hawking-mass} implies
\begin{equation*}
\begin{aligned}
m_H(S_\rho)
&=\left(\frac\rho2+a+O(\rho^{-1})\right)
\left(\frac{4a}\rho+O(\rho^{-2})\right)\\
&=2a+O(\rho^{-1}),
\end{aligned}
\end{equation*}
which proves \eqref{ch16:equation:terminal-hawking-harmonically-flat}.
\end{proof}

\begin{example}
\label{ch16:example:schwarzschild-isotropic-terminal}
For the Schwarzschild metric in isotropic coordinates, we write
\begin{equation*}
g=\left(1+\frac{m}{2\rho}\right)^4\delta,
\qquad a=\frac m2.
\end{equation*} Lemma \ref{ch16:lemma:terminal-hawking-harmonically-flat} implies $m_H(S_\rho)\to m$, in agreement with Example \ref{ch16:example:schwarzschild-spheres}. The same calculation also shows why the terms of order $\rho^{-1}$ in $H^2\,dA$ are essential because they carry precisely the ADM mass.
\end{example}

\subsection{Direct ADM flux in the isotropic model}
\label{ch16:subsection:direct-schwarzschild-flux}
The isotropic Schwarzschild calculation can also be carried out directly in the ADM gauge, complementing Lemma \ref{ch16:lemma:terminal-hawking-harmonically-flat}. Put
\begin{equation*}
g_{ij}=U^4\delta_{ij},\qquad U=1+\frac{m}{2\rho},
\qquad \rho=|x|\geq\frac m2.
\end{equation*}
For each fixed $i$, differentiation yields
\begin{equation*}
\sum_j\partial_jg_{ij}=4U^3\partial_iU,
\qquad
\sum_j\partial_ig_{jj}=12U^3\partial_iU.
\end{equation*}
Consequently, the ADM integrand is
\begin{equation}
\label{ch16:equation:isotropic-adm-integrand}
\sum_{i,j}(\partial_jg_{ij}-\partial_ig_{jj})\nu^i
=-8U^3\partial_\rho U.
\end{equation}
Since $\partial_\rho U=-m/(2\rho^2)$ and $U\to1$, integration over $S_\rho$ yields
\begin{equation}
\label{ch16:equation:isotropic-adm-flux-limit}
\frac1{16\pi}\lim_{\rho\to\infty}
\int_{S_\rho}-8U^3\partial_\rho U\,dA
=\frac1{16\pi}\lim_{\rho\to\infty}
\left(-8U^3\right)\left(-\frac{m}{2\rho^2}\right)4\pi\rho^2=m.
\end{equation}
This is the three-dimensional specialization of Definition \ref{ch16:defn:adm-mass}, because $\admfactor=16\pi$ for $n=3$.

At the isotropic horizon $\rho=m/2$, the conformal factor equals $2$, and hence
\begin{equation*}
|\Sigma|=2^4\cdot4\pi\left(\frac m2\right)^2=16\pi m^2.
\end{equation*}
The radial relation $r=\rho(1+m/(2\rho))^2$ identifies this surface with $r=2m$. Combining the flux calculation with Example \ref{ch16:example:schwarzschild-spheres} implies
\begin{equation*}
m_{\mathrm{ADM}}=m=m_H(S_{2m})=\sqrt{\frac{|\Sigma|}{16\pi}}.
\end{equation*}
These identities provide a consistent normalization for the ADM flux, the Hawking mass, and the horizon area throughout the monotonicity argument.

\subsection{The general terminal limit}
\label{ch16:subsection:general-terminal-limit}
The limit along coordinate spheres must be distinguished from the weaker terminal bound needed for the weak flow. For large coordinate spheres $S_R$, define
\begin{equation}
\label{ch16:equation:ricci-mass-functional}
M_R:=\frac{R}{8\pi}\int_{S_R}
\left(\frac{R_g}{2}-\operatorname{Ric}(\nu,\nu)\right)dA.
\end{equation}
Under the present $C^2_\tau$-asymptotic hypotheses with $\tau>1/2$ and $R_g\in L^1$, the Ricci-tensor characterization of mass yields
\begin{equation}
\label{ch16:equation:ricci-mass-identification}
\lim_{R\to\infty}M_R=m_{\mathrm{ADM}}(g).
\end{equation}
This is the ADM--Ricci mass identity of Miao--Tam \cite[Theorem 2.1]{ch16:MiaoTam2016}, in the decay range also recalled by Nerz \cite[Appendix A]{ch16:Nerz2015}. The contracted second Bianchi identity reads
\begin{equation*}
\operatorname{div}_g\left(\operatorname{Ric}_g-\frac12R_gg\right)=0.
\end{equation*}
It makes the limiting flux independent of the enclosing large surfaces.

\begin{lemma}
\label{ch16:lemma:quantitative-coordinate-spheres}
Let $(E^3,g)$ satisfy the $C^2_\tau$ asymptotic decay of Definition \ref{ch16:defn:asymptotically-flat-manifold}. For every sufficiently large coordinate radius $R$, the sphere $S_R$ satisfies
\begin{equation}
\label{ch16:equation:detailed-sphere-area-rate}
A_R=4\pi R^2\left(1+O(R^{-\tau})\right),
\qquad
\frac{r_R}{R}=1+O(R^{-\tau}),
\end{equation}
where $r_R:=\sqrt{A_R/(4\pi)}$, and its trace-free second fundamental form satisfies
\begin{equation}
\label{ch16:equation:detailed-sphere-umbilic-rate}
U_R:=\int_{S_R}|\mathring A|^2\,dA
=O(R^{-2\tau}).
\end{equation}
\end{lemma}
\begin{proof}
Choose angular coordinates $\theta^1,\theta^2$ on $\mathbb S^2$ and use the product coordinates $(r,\theta)$ on the end. Write
\begin{equation*}
g=dr^2+r^2g_{\mathbb S^2}+h,
\qquad
h=O(r^{-\tau}),
\qquad
\partial h=O(r^{-\tau-1}),
\end{equation*}
where the last two estimates are understood in the fixed coordinate frame. On $S_R$, the induced metric in the angular frame is therefore
\begin{equation}
\label{ch16:equation:detailed-induced-sphere-frame}
(h_R)_{ab}
=R^2(g_{\mathbb S^2})_{ab}+O(R^{2-\tau}).
\end{equation}
Its inverse and determinant satisfy
\begin{equation}
\label{ch16:equation:detailed-induced-sphere-inverse}
h_R^{ab}=R^{-2}g_{\mathbb S^2}^{ab}+O(R^{-2-\tau})
\end{equation}
and
\begin{equation*}
\sqrt{\det h_R}
=R^2\sqrt{\det g_{\mathbb S^2}}\left(1+O(R^{-\tau})\right).
\end{equation*}
The determinant identity follows by writing
\begin{equation*}
\det h_R=R^4\det g_{\mathbb S^2}\det(I+P),
\qquad P=O(R^{-\tau}),
\end{equation*}
and using $\det(I+P)=1+\operatorname{tr}P+O(|P|^2)$. Integration over the angles proves the first identity in \eqref{ch16:equation:detailed-sphere-area-rate}. For the area radius, the expansion of the square root yields
\begin{equation*}
\frac{r_R}{R}
=\left(1+O(R^{-\tau})\right)^{1/2}
=1+O(R^{-\tau}),
\end{equation*}
which completes \eqref{ch16:equation:detailed-sphere-area-rate}.

For the second fundamental form, let $\nu$ be the $g$-unit outward normal. Asymptotic flatness implies $\nu=\partial_r+O(R^{-\tau})$. In the angular frame, the formula $A_{ab}=\langle\nabla_{\partial_a}\partial_b,\nu\rangle_g$ and the Christoffel expansion yield
\begin{equation}
\label{ch16:equation:detailed-sphere-A-frame}
A_{ab}
=R(g_{\mathbb S^2})_{ab}+O(R^{1-\tau}).
\end{equation}
Indeed, the Euclidean radial Christoffel symbols supply the leading term, while every term containing $\partial g$ is of order $R^{-\tau-1}$ in the normalized frame. Taking the trace with \eqref{ch16:equation:detailed-induced-sphere-inverse} yields
\begin{equation}
\label{ch16:equation:detailed-sphere-H-rate}
H=h_R^{ab}A_{ab}
=\frac2R+O(R^{-\tau-1}).
\end{equation}
The mean part of $A$ is $Hh_R/2=R(g_{\mathbb S^2})_{ab}+O(R^{1-\tau})$, and subtraction yields
\begin{equation*}
\mathring A_{ab}=A_{ab}-\frac H2(h_R)_{ab}
=O(R^{1-\tau}).
\end{equation*}
If $\{e_1,e_2\}$ is a $g$-orthonormal frame on $S_R$, its coordinate coefficients are $O(R^{-1})$. Hence the orthonormal components obey
\begin{equation*}
\mathring A(e_a,e_b)=O(R^{-\tau-1}),
\qquad
|\mathring A|^2=O(R^{-2\tau-2}).
\end{equation*}
Multiplying by $A_R=O(R^2)$ proves \eqref{ch16:equation:detailed-sphere-umbilic-rate}. All implicit constants depend only on the fixed asymptotic chart and its decay constants.
\end{proof}

\begin{proposition}
\label{ch16:proposition:terminal-hawking-general}
Let $(E^3,g)$ satisfy Definition \ref{ch16:defn:asymptotically-flat-manifold} in dimension three, with $\tau>1/2$ and $R_g\in L^1(E)$. Then
\begin{equation}
\label{ch16:equation:terminal-hawking-general}
\lim_{R\to\infty}m_H(S_R)=m_{\mathrm{ADM}}(g).
\end{equation}
If, in addition, the hypotheses of Theorem \ref{ch16:theorem:HI-weak-flow} hold, then its weak flow satisfies the terminal bound
\begin{equation}
\label{ch16:equation:weak-terminal-upper-bound}
\limsup_{t\to\infty}m_H(\Sigma_t)\leq m_{\mathrm{ADM}}(g).
\end{equation}
Moreover, the full limit $L_\infty$ exists and satisfies $L_\infty\leq m_{\mathrm{ADM}}(g)$.
\end{proposition}
\begin{proof}
Fix $S_R$ and put
\begin{equation*}
A_R:=|S_R|,
\qquad r_R:=\sqrt{\frac{A_R}{4\pi}},
\qquad F_R:=\int_{S_R}H^2\,dA,
\qquad U_R:=\int_{S_R}|\mathring A|^2\,dA.
\end{equation*}
The Gauss equation and $|A|^2=|\mathring A|^2+H^2/2$ yield
\begin{equation*}
\frac{R_g}{2}-\operatorname{Ric}(\nu,\nu)
=K-\frac14H^2+\frac12|\mathring A|^2.
\end{equation*}
Since $\chi(S_R)=2$, Gauss--Bonnet implies $\int K=4\pi$. Integration implies
\begin{equation}
\label{ch16:equation:MR-integrated-gauss}
M_R
=\frac R2-\frac{R}{32\pi}F_R+\frac{R}{16\pi}U_R.
\end{equation}
On the other hand, Definition \ref{ch16:defn:hawking-mass} reads
\begin{equation}
\label{ch16:equation:hawking-area-radius-identity}
m_H(S_R)=\frac{r_R}{2}\left(1-\frac{F_R}{16\pi}\right)
=\frac{r_R}{2}-\frac{r_R}{32\pi}F_R.
\end{equation}
Multiplying \eqref{ch16:equation:MR-integrated-gauss} by $r_R/R$ and subtracting the result from \eqref{ch16:equation:hawking-area-radius-identity} establishes the exact identity
\begin{equation}
\label{ch16:equation:hawking-ricci-exact-identity}
m_H(S_R)=\frac{r_R}{R}M_R-\frac{r_R}{16\pi}U_R.
\end{equation}
It remains to estimate the two factors. Lemma \ref{ch16:lemma:quantitative-coordinate-spheres} implies
\begin{equation}
\label{ch16:equation:sphere-area-radius-error}
A_R=4\pi R^2\left(1+O(R^{-\tau})\right),
\qquad \frac{r_R}{R}=1+O(R^{-\tau}),
\end{equation}
and
\begin{equation}
\label{ch16:equation:umbilic-integral-error}
U_R=O(R^{-2\tau}),
\qquad r_RU_R=O(R^{1-2\tau})\longrightarrow0
\end{equation}
because $\tau>1/2$. Since $M_R$ is bounded by \eqref{ch16:equation:ricci-mass-identification}, the estimates \eqref{ch16:equation:sphere-area-radius-error}--\eqref{ch16:equation:umbilic-integral-error} reduce \eqref{ch16:equation:hawking-ricci-exact-identity} to \eqref{ch16:equation:terminal-hawking-general}.

For the weak flow, Huisken--Ilmanen's exhaustion and terminal estimates imply \eqref{ch16:equation:weak-terminal-upper-bound} \cite[Section 7]{ch05:HuiskenIlmanen2001}. Monotonicity implies the existence of $L_\infty\in(-\infty,\infty]$, and the upper bound makes $L_\infty$ finite with $L_\infty\leq m_{\mathrm{ADM}}(g)$. The terminal step uses weak-flow exhaustion, Hawking-mass monotonicity, and the terminal upper bound.
\end{proof}

\begin{remark}
\label{ch16:remark:terminal-limit-versus-pointwise-expansion}
The proof of \eqref{ch16:equation:terminal-hawking-general} uses integrated Gauss identities and the error estimates \eqref{ch16:equation:sphere-area-radius-error}--\eqref{ch16:equation:umbilic-integral-error}. Under additional strong asymptotic convergence of the weak-flow leaves, the same identities also imply $L_\infty=m_{\mathrm{ADM}}$. The resulting terminal statement in the present generality is \eqref{ch16:equation:weak-terminal-upper-bound}.
\end{remark}

\subsection{Proof of the connected-horizon inequality}
\label{ch16:subsection:proof-penrose-connected}
The initial-value, monotonicity, and terminal estimates now form the complete mass--area chain.
\begin{proof}
Let $\Sigma_0=\Sigma$. Strict outer minimality and the outermost property place $\Sigma_0$ within the weak-flow existence and monotonicity theorem, Theorem \ref{ch16:theorem:HI-weak-flow}. Since $\Sigma_0$ is minimal, its initial Hawking mass is
\begin{equation}
\label{ch16:equation:penrose-initial-value}
m_H(\Sigma_0)=\sqrt{\frac{|\Sigma|}{16\pi}}.
\end{equation}
For every $t>0$, weak Geroch monotonicity \eqref{ch16:equation:weak-hawking-monotonicity} yields
\begin{equation*}
m_H(\Sigma_t)\geq m_H(\Sigma_0).
\end{equation*}
By monotonicity, the full limit
\begin{equation*}
L_\infty:=\lim_{t\to\infty}m_H(\Sigma_t)
\end{equation*}
exists. Proposition \ref{ch16:proposition:terminal-hawking-general} implies $L_\infty\leq m_{\mathrm{ADM}}(g)$, and hence
\begin{equation}
\label{ch16:equation:penrose-terminal-chain}
\sqrt{\frac{|\Sigma|}{16\pi}}
=m_H(\Sigma_0)
\leq L_\infty
\leq m_{\mathrm{ADM}}(g).
\end{equation}
The connected-component inequality \eqref{ch16:equation:penrose-connected} follows. The equality analysis below retains the nonnegative terminal defect $m_{\mathrm{ADM}}-L_\infty$ explicitly.
\end{proof}

\subsection{Defect form of the inequality}
\label{ch16:subsection:penrose-defect}
The proof also records the quantitative defect behind the inequality. On every smooth interval, define the nonnegative Geroch integrand
\begin{equation}
\label{ch16:equation:geroch-defect-notation}
\mathcal G_t:=16\pi-8\pi\chi(\Sigma_t)
+\int_{\Sigma_t}\left(2R_g+2|\mathring A|^2
+4H^{-2}|\nabla_\Sigma H|^2\right)dA.
\end{equation}
Then \eqref{ch16:equation:hawking-monotone-alternative} yields
\begin{equation*}
\frac{d}{dt}m_H(\Sigma_t)
=\frac{|\Sigma_0|^{1/2}e^{t/2}}{128\pi^{3/2}}\mathcal G_t.
\end{equation*}
For each finite $T$, the weak Geroch monotonicity formula of Huisken--Ilmanen, together with the nonnegative jump contribution from Lemma \ref{ch16:lemma:jump-area-curvature}, yields
\begin{equation}
\label{ch16:equation:finite-time-mass-accounting}
m_H(\Sigma_T)-m_H(\Sigma_0)
\geq\int_0^T\frac{|\Sigma_0|^{1/2}e^{t/2}}{128\pi^{3/2}}
\mathcal G_t\,dt+
\sum_{0<s<T}\Delta_{\mathrm{jump}}m_H(s).
\end{equation}
The weak-flow form supplied by \cite[H$^2$ Growth Formula 5.7 and Geroch Monotonicity Formula 5.8]{ch05:HuiskenIlmanen2001} is an inequality after the elliptic-regularization limit. Both terms on the right are nonnegative and non-decreasing in $T$. Since $m_H(\Sigma_T)$ has the finite limit $L_\infty$, monotone convergence yields finite limits for both terms. Define the terminal defect
\begin{equation}
\label{ch16:equation:terminal-defect-definition}
D_\infty:=m_{\mathrm{ADM}}(g)-L_\infty\geq0.
\end{equation}
Taking $T\to\infty$ in \eqref{ch16:equation:finite-time-mass-accounting} and using $m_H(\Sigma_0)=\sqrt{|\Sigma|/(16\pi)}$ yields
\begin{equation}
\label{ch16:equation:penrose-mass-accounting}
\boxed{
m_{\mathrm{ADM}}-\sqrt{\frac{|\Sigma|}{16\pi}}
\geq D_\infty+
\int_0^\infty\frac{|\Sigma_0|^{1/2}e^{t/2}}{128\pi^{3/2}}
\mathcal G_t\,dt+
\sum_{\text{jumps}}\Delta_{\mathrm{jump}}m_H.}
\end{equation}
Every term on the right is nonnegative. In particular, the defect $D_\infty$ explicitly records the difference between ADM mass and the actual terminal Hawking-mass limit.

\begin{corollary}
\label{ch16:corollary:zero-deficit-characterization}
If
\begin{equation*}
m_{\mathrm{ADM}}=\sqrt{\frac{|\Sigma|}{16\pi}},
\end{equation*}
then $D_\infty=0$ and $\mathcal G_t=0$ on every smooth interval, and $\Delta_{\mathrm{jump}}m_H=0$ at every jump. On every regular leaf this implies $\chi=2$ and $R_g=0$, together with $\mathring A=0$ and $\nabla_\Sigma H=0$.
\end{corollary}
\begin{proof}
Write the mass-accounting inequality schematically as
\begin{equation}
\label{ch16:equation:detailed-zero-deficit-terms}
0=m_{\mathrm{ADM}}-\sqrt{\frac{|\Sigma|}{16\pi}}
\geq D_\infty+I_{\mathrm{smooth}}+I_{\mathrm{jump}},
\end{equation}
where
\begin{equation*}
I_{\mathrm{smooth}}
:=\int_0^\infty\frac{|\Sigma_0|^{1/2}e^{t/2}}{128\pi^{3/2}}
\mathcal G_t\,dt
\geq0
\end{equation*}
and $I_{\mathrm{jump}}$ is the sum of the nonnegative jump increments. Since $D_\infty\geq0$, equation \eqref{ch16:equation:detailed-zero-deficit-terms} forces
\begin{equation}
\label{ch16:equation:detailed-zero-deficit-all-zero}
D_\infty=0,
\qquad
I_{\mathrm{smooth}}=0,
\qquad
I_{\mathrm{jump}}=0.
\end{equation}
For every finite $T$, the integral up to $T$ is bounded by $I_{\mathrm{smooth}}=0$. Because the prefactor $e^{t/2}$ is positive and $\mathcal G_t\geq0$, this implies $\mathcal G_t=0$ on every smooth interval.

The Euler-characteristic part is nonnegative on the connected leaves supplied by the weak-flow theory. Thus the vanishing of $\mathcal G_t$ yields separately
\begin{equation}
\label{ch16:equation:detailed-zero-deficit-Gauss-parts}
16\pi-8\pi\chi(\Sigma_t)=0,
\qquad
\int_{\Sigma_t}R_g\,dA=0,
\end{equation}
and
\begin{equation}
\label{ch16:equation:detailed-zero-deficit-geometry-parts}
\int_{\Sigma_t}|\mathring A|^2\,dA=0,
\qquad
\int_{\Sigma_t}H^{-2}|\nabla_\Sigma H|^2\,dA=0.
\end{equation}
The first identity implies $\chi(\Sigma_t)=2$. Since $R_g\geq0$ and the remaining integrands are nonnegative, their integrals vanish precisely when
\begin{equation}
\label{ch16:equation:detailed-zero-deficit-pointwise}
R_g=0,
\qquad
\mathring A=0,
\qquad
\nabla_\Sigma H=0
\end{equation}
on the regular leaves. Each nonnegative contribution vanishes separately.

At a jump, Lemma \ref{ch16:lemma:jump-area-curvature} and the explicit difference \eqref{ch16:equation:detailed-jump-hawking-difference} yield
\begin{equation*}
\Delta_{\mathrm{jump}}m_H(s)
=\frac{\sqrt{A_s}}{64\pi^{3/2}}
\left(F_{\Sigma_s}-F_{\Sigma_s^+}\right).
\end{equation*}
Since $I_{\mathrm{jump}}=0$, every such increment vanishes, and $F_{\Sigma_s^+}=F_{\Sigma_s}$. The equality-regularity statement in Theorem \ref{ch16:theorem:HI-weak-flow}(vii) then excludes nontrivial minimizing-hull jumps and supplies the smooth spherical foliation used in the subsequent radial integration.
\end{proof}

\subsection{Component and total-area statements}
\label{ch16:subsection:component-total-comparison}
If $\Sigma$ has components $\Sigma_1,\dots,\Sigma_N$, applying the preceding argument to $\Sigma_j$ yields
\begin{equation}
\label{ch16:equation:component-penrose}
m_{\mathrm{ADM}}\geq\sqrt{\frac{|\Sigma_j|}{16\pi}}
\qquad(j=1,\dots,N).
\end{equation}
The connected inverse-flow proof establishes these component bounds. The inequality with $\sum_j|\Sigma_j|$ under the square root is strictly stronger when at least two components have positive area, and the square-root scaling prevents an algebraic deduction from \eqref{ch16:equation:component-penrose}. Bray's conformal flow supplies this stronger total-area statement.

\subsection{Equality and Schwarzschild Rigidity}
\label{ch16:section:penrose-rigidity}
The equality argument consists of two steps. First, the vanishing Penrose deficit eliminates every nonnegative term in the weak Geroch formula. Second, the resulting foliation is integrated in radial coordinates. We separate the general equality conclusion of the weak-flow theory from the explicit computation, which uses precisely the curvature conditions supplied by the equality analysis.

\subsubsection{Vanishing of all flow defects}
\label{ch16:subsection:all-defects-vanish}
Under equality, nonnegativity eliminates the smooth-flow defects and all strict outward jumps.
\begin{proposition}
\label{ch16:proposition:equality-defects}
Assume the hypotheses of Theorem \ref{ch16:theorem:penrose-connected} and
\begin{equation}
\label{ch16:equation:penrose-equality-assumption}
m_{\mathrm{ADM}}(g)=\sqrt{\frac{|\Sigma|}{16\pi}}.
\end{equation}
Let $\{\Sigma_t\}$ be the Huisken--Ilmanen weak flow starting at $\Sigma$. Then:
\begin{itemize}
\item[(i)] $m_H(\Sigma_t)=m_{\mathrm{ADM}}$ for every $t\geq0$;
\item[(ii)] there is no strict outward jump;
\item[(iii)] on every smooth interval, one has $\chi(\Sigma_t)=2$ and $R_g=0$ on $\Sigma_t$, while $\mathring A=0$ and $\nabla_\Sigma H=0$;
\item[(iv)] the flow is smooth for $t>0$ and determines a foliation of the exterior by topological two-spheres.
\end{itemize}
\end{proposition}
\begin{proof}
The terminal chain \eqref{ch16:equation:penrose-terminal-chain} and \eqref{ch16:equation:penrose-equality-assumption} imply
\begin{equation*}
m_H(\Sigma_0)=L_\infty=m_{\mathrm{ADM}},
\qquad D_\infty=m_{\mathrm{ADM}}-L_\infty=0.
\end{equation*}
Monotonicity then implies $m_H(\Sigma_t)=m_H(\Sigma_0)$ for every $t\geq0$. In the finite-time inequality \eqref{ch16:equation:finite-time-mass-accounting}, the left side is zero, while both terms on the right are nonnegative. Therefore
\begin{equation*}
\int_0^T e^{t/2}\mathcal G_t\,dt=0,
\qquad
\sum_{0<s<T}\Delta_{\mathrm{jump}}m_H(s)=0
\qquad(T>0).
\end{equation*}
Since $e^{t/2}>0$, it follows that $\mathcal G_t=0$ on every smooth interval. By \eqref{ch16:equation:geroch-defect-notation}, this is equivalent to
\begin{equation*}
16\pi-8\pi\chi(\Sigma_t)=0,
\qquad \int_{\Sigma_t}R_g\,dA=0,
\qquad \int_{\Sigma_t}|\mathring A|^2\,dA=0,
\qquad \int_{\Sigma_t}H^{-2}|\nabla_\Sigma H|^2\,dA=0.
\end{equation*}
Nonnegativity of each integrand implies $\chi=2$ and $R_g=0$, together with $\mathring A=0$ and $\nabla_\Sigma H=0$ pointwise on the regular leaves. Finally, Theorem \ref{ch16:theorem:HI-weak-flow}(vii), the equality-regularity input of Huisken--Ilmanen, makes all minimizing-hull jumps trivial and provides the smooth spherical foliation for $t>0$.
\end{proof}

The next lemma isolates the level-set and Gauss identities used in the rigidity step. The full equality hypothesis relates scalar-flatness, umbilicity, and the flow evolution in this argument.

\begin{lemma}
\label{ch16:lemma:weak-flow-equality-geometry}
Under the conclusions of Proposition \ref{ch16:proposition:equality-defects}, the mean curvature $H$ is constant on each $\Sigma_t$, each $\Sigma_t$ is a round sphere with its induced metric, and the ambient metric on the swept region is a warped product
\begin{equation}
\label{ch16:equation:equality-warped-product}
g=ds^2+r(s)^2g_{\mathbb S^2}.
\end{equation}
Moreover, after normalizing $r(0)=\sqrt{|\Sigma|/(4\pi)}$, one has
\begin{equation}
\label{ch16:equation:equality-area-radius}
|\Sigma_t|=4\pi r(t)^2,
\qquad r(t)=r(0)e^{t/2},
\end{equation}
and
\begin{equation}
\label{ch16:equation:equality-H2}
H(t)^2=\frac4{r(t)^2}-\frac{4r(0)}{r(t)^3}.
\end{equation}
\end{lemma}
\begin{proof}
By Proposition \ref{ch16:proposition:equality-defects}, one has $\nabla_\Sigma H=0$ and $H=H(t)$ on each leaf, and $\mathring A=0$ yields
\begin{equation}
\label{ch16:equation:equality-umbilic-A}
A_{ab}=\frac H2(g_\Sigma)_{ab},
\qquad |A|^2=\frac{H^2}{2}.
\end{equation}
On a leaf of constant spatial $H$, one has $\Delta_\Sigma(H^{-1})=0$. The mean-curvature evolution \eqref{ch16:equation:mean-curvature-evolution-imcf} reduces to
\begin{equation*}
H'=-\frac{|A|^2+\operatorname{Ric}(\nu,\nu)}H
=-\frac{H^2/2+\operatorname{Ric}(\nu,\nu)}H.
\end{equation*}
Equivalently, we obtain
\begin{equation}
\label{ch16:equation:equality-ricci-constant}
\operatorname{Ric}(\nu,\nu)=-HH'-\frac{H^2}{2},
\end{equation}
which depends only on $t$. Using $R_g=0$, \eqref{ch16:equation:equality-umbilic-A}, and the Gauss equation \eqref{ch16:equation:gauss-equation-3d}, we obtain
\begin{equation}
\label{ch16:equation:equality-gauss-constant}
K_\Sigma=-\operatorname{Ric}(\nu,\nu)+\frac{H^2}{4}
=HH'+\frac{3H^2}{4}.
\end{equation}
Thus $K_\Sigma$ is constant on $\Sigma_t$. Gauss--Bonnet and $A(t)=|\Sigma_t|$ yield
\begin{equation*}
K_\Sigma=\frac1{A(t)}\int_{\Sigma_t}K_\Sigma\,dA
=\frac{4\pi}{A(t)}=\frac1{r(t)^2}>0.
\end{equation*}
A connected closed surface of constant positive Gauss curvature $r(t)^{-2}$ is isometric to the round sphere of radius $r(t)$. Write $h(t)$ for the induced metric in fixed normal-flow coordinates. Equation \eqref{ch16:equation:variation-metric-normal} and umbilicity yield
\begin{equation}
\label{ch16:equation:equality-induced-metric-evolution}
\partial_t h=2H^{-1}A=2H^{-1}\frac H2h=h.
\end{equation}
Fix any reference time $t_0>0$ and choose angular coordinates for which $h(t_0)=r(t_0)^2g_{\mathbb S^2}$. Solving \eqref{ch16:equation:equality-induced-metric-evolution} yields
\begin{equation}
\label{ch16:equation:equality-induced-metric-fixed-sphere}
h(t)=e^{t-t_0}h(t_0)
=r(t_0)^2e^{t-t_0}g_{\mathbb S^2}
=r(t)^2g_{\mathbb S^2},
\end{equation}
because $r(t)=r(t_0)e^{(t-t_0)/2}$. Since the flow is normal, its coordinates eliminate all $dt\,d\theta$ terms and yield
\begin{equation}
\label{ch16:equation:equality-flow-metric}
g=H(t)^{-2}dt^2+r(t)^2g_{\mathbb S^2}.
\end{equation}
If $s$ denotes normal arclength, then $ds=H^{-1}dt$, and \eqref{ch16:equation:equality-flow-metric} is exactly $g=ds^2+r(s)^2g_{\mathbb S^2}$.

It remains to determine $r(t)$ and $H(t)$. Smooth inverse mean curvature flow satisfies $A'(t)=A(t)$, hence
\begin{equation*}
A(t)=A(0)e^t,
\qquad
r(t)=\sqrt{\frac{A(t)}{4\pi}}=r(0)e^{t/2}.
\end{equation*}
Corollary \ref{ch16:corollary:H2-ODE}, with $F(0)=0$, yields
\begin{equation*}
F(t)=16\pi(1-e^{-t/2}).
\end{equation*}
Since $H$ is spatially constant, one has $F(t)=H(t)^2A(t)$. Therefore
\begin{equation*}
H(t)^2
=\frac{16\pi(1-e^{-t/2})}{4\pi r(t)^2}
=\frac4{r(t)^2}\left(1-\frac{r(0)}{r(t)}\right)
=\frac4{r(t)^2}-\frac{4r(0)}{r(t)^3},
\end{equation*}
which is \eqref{ch16:equation:equality-H2}.
\end{proof}

\subsubsection{Integration of the warped product}
\label{ch16:subsection:integration-schwarzschild}
A radial reparametrization converts the equality geometry into the standard Schwarzschild exterior.
\begin{theorem}
\label{ch16:theorem:warped-product-schwarzschild}
Let a three-metric on $[0,\infty)_t\times\mathbb S^2$ be given by an inverse-flow warped product satisfying \eqref{ch16:equation:equality-warped-product}--\eqref{ch16:equation:equality-H2}. Put $m=r(0)/2$. Then the normal arclength coordinate $s$ yields
\begin{equation}
\label{ch16:equation:warped-product-schwarzschild}
g=\left(1-\frac{2m}{r}\right)^{-1}dr^2+r^2g_{\mathbb S^2},
\qquad r\geq r(0)=2m.
\end{equation}
\end{theorem}
\begin{proof}
Let $r=r(t)$ and let $s$ be the arclength coordinate normal to the spherical leaves. The flow velocity is $H^{-1}\nu$, and hence
\begin{equation*}
\frac{dr}{ds}=\frac{dr/dt}{ds/dt}
=\frac{dr}{dt}\frac1{ds/dt}
=\frac{dr}{dt}H.
\end{equation*}
Here $ds/dt=1/H$ is the normal speed. By \eqref{ch16:equation:equality-area-radius}, one has $dr/dt=r/2$. Therefore
\begin{equation*}
\frac{dr}{ds}=\frac{rH}{2}
=\sqrt{1-\frac{r(0)}r},
\end{equation*}
where the last equality uses \eqref{ch16:equation:equality-H2}. Taking the positive branch for $t>0$ and inverting yields
\begin{equation*}
\frac{ds}{dr}=\left(1-\frac{r(0)}r\right)^{-1/2}.
\end{equation*}
Since $g=ds^2+r^2g_{\mathbb S^2}$, substitution produces
\begin{equation*}
g=\left(1-\frac{r(0)}r\right)^{-1}dr^2+r^2g_{\mathbb S^2}.
\end{equation*}
Setting $r(0)=2m$ implies \eqref{ch16:equation:warped-product-schwarzschild}. The initial minimal sphere is at $r=r(0)$, and the positive-time metric extends smoothly up to it as a minimal boundary.
\end{proof}

\begin{remark}
\label{ch16:remark:isotropic-coordinate-check}
The change of variables
\begin{equation*}
r=\rho\left(1+\frac{m}{2\rho}\right)^2,
\qquad \rho\geq\frac m2,
\end{equation*}
transforms \eqref{ch16:equation:warped-product-schwarzschild} into
\begin{equation*}
g=\left(1+\frac{m}{2\rho}\right)^4\delta.
\end{equation*}
At $\rho=m/2$, one has $r=2m$, and the area is $4\pi(2m)^2=16\pi m^2$. This directly verifies that the integrated model saturates the Penrose inequality.
\end{remark}

\subsubsection{Completion of the equality proof}
\label{ch16:subsection:completion-equality-proof}
It remains to combine the model computation with the warped-product rigidity established above.
\begin{proof}
We first verify the model case. For every centered sphere in the Schwarzschild exterior, Example \ref{ch16:example:schwarzschild-spheres} computes
\begin{equation}
\label{ch16:equation:detailed-completion-model-hawking}
m_H(S_r)=m
\qquad(r\geq2m).
\end{equation}
At the horizon, the sphere $S_{2m}$ has area $16\pi m^2$, and hence
\begin{equation*}
m=\sqrt{\frac{16\pi m^2}{16\pi}}.
\end{equation*}
Thus the Schwarzschild exterior satisfies equality.

Conversely, assume equality in Theorem \ref{ch16:theorem:penrose-connected}. Proposition \ref{ch16:proposition:equality-defects} removes every smooth and jump defect and supplies the smooth spherical foliation. Lemma \ref{ch16:lemma:weak-flow-equality-geometry} then establishes the area-radius relation
\begin{equation}
\label{ch16:equation:detailed-completion-radius}
|\Sigma_t|=4\pi r(t)^2,
\qquad r(t)=r(0)e^{t/2},
\end{equation}
and the curvature formula \eqref{ch16:equation:equality-H2}. Theorem \ref{ch16:theorem:warped-product-schwarzschild} integrates these identities into the isometry
\begin{equation}
\label{ch16:equation:detailed-completion-isometry}
g=\left(1-\frac{2m}{r}\right)^{-1}dr^2+r^2g_{\mathbb S^2},
\qquad m=\frac{r(0)}2.
\end{equation}
The map is defined by the normal-flow coordinates: the time variable is converted to normal arclength and then to $r$. Its domain is the entire swept exterior because the weak flow exhausts it and all jumps are trivial.

At the initial horizon, the area satisfies $|\Sigma|=4\pi r(0)^2$. The equality assumption implies
\begin{equation}
\label{ch16:equation:detailed-completion-mass-match}
m_{\mathrm{ADM}}(g)
=\sqrt{\frac{4\pi r(0)^2}{16\pi}}
=\frac{r(0)}2
=m.
\end{equation}
The isometry maps $\Sigma$ to $\{r=r(0)\}=\{r=2m\}$, which is the Schwarzschild horizon. The ADM mass computed from the flow normalization agrees with the ADM mass of the original metric, yielding both the isometric form and the identification of $\Sigma$.
\end{proof}

\subsubsection{Harmonic coordinates in the equality model}
\label{ch16:subsection:equality-harmonic-coordinates}
For the metric \eqref{ch16:equation:warped-product-schwarzschild}, one has $R_g=0$, while its three-dimensional Ricci tensor is generally nonzero. Indeed, in normal arclength coordinates we have $(r')^2=1-2m/r$ and $r''=m/r^2$. In the orthonormal frame $\{\partial_s,r^{-1}e_1,r^{-1}e_2\}$, where $\{e_1,e_2\}$ is an orthonormal frame on $\mathbb S^2$, the warped-product curvature formulas yield
\begin{equation}
\label{ch16:equation:schwarzschild-spatial-ricci}
(\operatorname{Ric}_{ab})
=\operatorname{diag}\left(-\frac{2m}{r^3},\frac{m}{r^3},\frac{m}{r^3}\right),
\qquad
R_g=\sum_{a=1}^3\operatorname{Ric}_{aa}=0.
\end{equation}
Consequently, on any smooth one-ended filling $(\widehat M,\widehat g)$ with global harmonic functions $u_i$, the summed Bochner identity retains its Ricci term:
\begin{equation}
\label{ch16:equation:equality-bochner-ricci-retained}
\frac12\Delta_{\widehat g}\sum_i|\nabla_{\widehat g}u_i|_{\widehat g}^2
=\sum_i|\nabla_{\widehat g}^2u_i|_{\widehat g}^2
+\sum_i\operatorname{Ric}_{\widehat g}
(\nabla_{\widehat g}u_i,\nabla_{\widehat g}u_i).
\end{equation}
The filling changes only the compactly supported part of the global integral and preserves the terminal ADM flux. Thus \eqref{ch16:equation:equality-bochner-ricci-retained} supplies the asymptotic mass normalization. Independently, the Schwarzschild form is derived from \eqref{ch16:equation:equality-ricci-constant}--\eqref{ch16:equation:equality-flow-metric} and the radial integration above.

\subsubsection{Near-equality and quantitative defects}
\label{ch16:subsection:near-equality}
The mass-accounting formula also provides a qualitative stability statement. If
\begin{equation*}
\delta:=m_{\mathrm{ADM}}-\sqrt{\frac{|\Sigma|}{16\pi}}
\end{equation*}
is small, then \eqref{ch16:equation:penrose-mass-accounting} implies
\begin{equation}
\label{ch16:equation:near-equality-all-defects}
0\leq D_\infty\leq\delta,
\qquad
0\leq\sum_{\mathrm{jumps}}\Delta_{\mathrm{jump}}m_H\leq\delta.
\end{equation}
Since $\chi\leq2$ and $e^{t/2}\geq1$, the same identity establishes the following estimate for every $T>0$.
\begin{equation}
\label{ch16:equation:near-equality-integrated-defects}
\begin{aligned}
&\int_0^T\int_{\Sigma_t}
\left(R_g+|\mathring A|^2+2H^{-2}|\nabla_\Sigma H|^2\right)dA\,dt\\
&\qquad\leq
\frac{64\pi^{3/2}}{|\Sigma|^{1/2}}\,
\delta.
\end{aligned}
\end{equation}
The integrand satisfies $\mathcal G_t\geq2\int(R_g+|\mathring A|^2+2H^{-2}|\nabla_\Sigma H|^2)dA$; inserting this bound into the integral term of \eqref{ch16:equation:penrose-mass-accounting} establishes the stated constant.

\clearpage
\section{The Conformal Flow and the Total-Area Inequality}
\label{ch16:section:conformal-flow}
Bray's conformal flow supplies the total-area statement for multiple horizons \cite{ch05:Bray2001}, extending beyond the connected-component conclusion of inverse mean curvature flow. Its ADM mass is non-increasing, and its terminal geometry is Schwarzschild; the positive mass theorem enters through this mass monotonicity. These flow inputs complement the harmonic-coordinate mass identity of Section \ref{ch16:section:proof-adm-nonnegativity}. For general $R_g\geq0$, we use the standard three-dimensional positive mass theorem \cite{ch15:SchoenYau1981,ch15:Witten1981}.

\subsection{Conformal identities and Bray's initial data}
\label{ch16:subsection:scalar-flat-normalization}
Bray's construction starts with a metric $g_0$ which is harmonically flat at infinity after the standard density reduction, has nonnegative scalar curvature, and carries the chosen outer-minimizing horizon. For any conformal metric $\widetilde g=U^4g$, we use
\begin{equation}
\label{ch16:equation:conformal-scalar-3d}
R_{\widetilde g}=U^{-5}\left(-8\Delta_gU+R_gU\right).
\end{equation}
In particular, the term $R(g_0)$ is retained in the analysis of the flow. The conformal Laplacian is $L_gU=\Delta_gU-\frac18R_gU$, and the flow uses the harmonic velocity problem below. The family $g_t=u_t^4g_0$ remains conformal to the fixed base metric $g_0$.

\subsection{Definition of Bray's flow}
\label{ch16:subsection:bray-flow-definition}
Let $\Sigma_t$ be the outermost minimal-area enclosure of the original surface $\Sigma_0$ in $(M,g_t)$ in the chosen end, and let $M_t$ be its exterior. The flow is defined by first-order equations with left and right modifications at times when $\Sigma_t$ jumps. On smooth time intervals, one writes
\begin{equation}
\label{ch16:equation:bray-metric-flow}
g_t=u_t^4g_0,
\qquad
u_t=1+\int_0^t v_s\,ds.
\end{equation}
The velocity $v_t$ vanishes in the filled interior and solves
\begin{equation}
\label{ch16:equation:bray-velocity}
\begin{cases}
\Delta_{g_0}v_t=0 & \text{in }M_t,\\
v_t=0 & \text{on }\Sigma_t,\\
v_t(x)\longrightarrow -e^{-t} & \text{as }|x|\to\infty.
\end{cases}
\end{equation}
Equation \eqref{ch16:equation:bray-velocity} is Bray's velocity equation for the fixed base metric $g_0$, with $R(g_0)$ retained in the scalar-curvature formula. At discrete outward jumps, the exterior domain and the velocity are replaced by their one-sided minimizing-hull versions. The detailed discretized construction and its compactness are given in \cite[Sections 3--4 and Appendix E]{ch05:Bray2001}.

The boundary condition $v_t=0$ implies that the conformal factor has zero first-order time variation at the instantaneous horizon. Since $\Sigma_t$ is minimal, its own motion has zero first-order area variation. These two facts explain the area conservation stated below. The asymptotic condition $v_t\to-e^{-t}$ fixes the time scale and leads to a finite limiting mass after rescaling.

\subsection{Maximum principle and the velocity sign}
\label{ch16:subsection:conformal-velocity-maximum}
The velocity equation \eqref{ch16:equation:bray-velocity} has sign information that enters the mass calculation. On every smooth interval, the function $v_t$ is harmonic in $M_t$, vanishes on $\Sigma_t$, and tends to $-e^{-t}$ at infinity. The maximum principle implies
\begin{equation}
\label{ch16:equation:conformal-velocity-bound}
-e^{-t}\leq v_t(x)\leq0,\qquad x\in M_t.
\end{equation}
For the upper bound, the function $v_t$ cannot have an interior positive maximum and is non-positive at both boundaries. For the lower bound, the constant function $-e^{-t}$ is harmonic, agrees with the limiting value at infinity, and lies below the boundary value $0$ on $\Sigma_t$.

To identify the first nontrivial asymptotic coefficient, write
\begin{equation}
\label{ch16:equation:conformal-velocity-expansion}
v_t=-e^{-t}+\frac{c_t}{r}+O(r^{-2}),
\qquad w_t:=v_t+e^{-t}.
\end{equation}
Then $w_t$ is harmonic, tends to zero at infinity, and equals $e^{-t}>0$ on the inner boundary. The maximum principle implies $w_t>0$ in the exterior. If $c_t<0$, the expansion $w_t=c_t/r+O(r^{-2})$ contradicts this positivity on sufficiently large spheres, and $c_t\geq0$.

It remains to exclude the zero monopole coefficient. Differentiating the harmonic asymptotic expansion yields
\begin{equation*}
\nabla w_t=-c_t\frac{x}{r^3}+O(r^{-3}).
\end{equation*}
If $c_t=0$, it follows that $|\nabla w_t|=O(r^{-3})$. For large coordinate spheres $S_\rho$, the divergence theorem on $M_t\cap B_\rho$ yields
\begin{equation*}
\int_{\Sigma_t}\partial_{\nu_{\mathrm{out}}}w_t\,dA
+\int_{S_\rho}\partial_{\nu_{\mathrm{out}}}w_t\,dA=0,
\end{equation*}
where $\nu_{\mathrm{out}}$ is the outward normal of the enclosed exterior domain. The outer integral is bounded by $C\rho^{-1}$ and tends to zero. Consequently, the inner boundary integral must be zero. On the other hand, the function $w_t$ attains its positive maximum on $\Sigma_t$, and $w_t<e^{-t}$ in the exterior by the strong maximum principle. Since $\nu_{\mathrm{out}}$ points into the filled interior at the inner boundary, the maximum principle implies $\partial_{\nu_{\mathrm{out}}}w_t\geq0$ on $\Sigma_t$. The Hopf boundary point principle provides a point at which this derivative is strictly positive, and continuity then makes the inner boundary integral strictly positive. This contradiction proves $c_t>0$.

The elliptic boundary-value problem determines the strict sign of $c_t$. Bray's reflection and conformal-compactification comparison converts this sign, together with the positive mass theorem, into the mass-monotonicity inequality.

The scalar-curvature formula explains why this elliptic problem preserves the geometric constraint. In three dimensions, the formula reads
\begin{equation*}
R_{u^4g}=u^{-5}\left(-8\Delta_gu+R_gu\right).
\end{equation*}
The harmonic velocity, zero boundary value, and asymptotic normalization produce a well-posed elliptic problem with geometrically useful sign information. When the scalar-curvature formula is applied to $u_t$, the term $R(g_0)$ is retained. At a smooth time $t$, outward nesting makes the harmonic equation for $v_s$ available at every point of $M_t$ for all $s\leq t$. Integration of these equations implies $\Delta_{g_0}u_t=0$ on $M_t$. The identity $R_{g_t}=u_t^{-5}R_{g_0}u_t$ and positivity of $u_t$ preserve nonnegative scalar curvature. At minimizing-hull jumps, the same reasoning is applied to the one-sided exterior problems with the scalar-curvature identity retained at each time.

\subsection{Curvature, area, and mass monotonicity}
\label{ch16:subsection:conformal-monotonicity}
Bray's construction links scalar-curvature preservation and constant horizon area to mass decay and a suitably rescaled Schwarzschild terminal limit. We first make the mass convention explicit. Write $\mathcal U_t:=u_tU_0=A_t+B_tr^{-1}+O(r^{-2})$ for the total conformal factor on the harmonically flat end, with $U_0\to1$. The raw charted flux is $2A_t^3B_t$, whereas Bray's harmonically flat mass is $2A_tB_t$. The normalized chart $y=A_t^2x$ identifies the latter with the ADM mass used in this paper:
\begin{equation}
\label{ch16:equation:bray-mass-convention}
m(t):=2A_tB_t=A_t^{-2}\mathfrak m_\Phi(g_t)=m_{\mathrm{ADM}}(g_t).
\end{equation}
Here $A_t=e^{-t}$. Thus Bray's mass--capacity formula can be used without changing the normalization adopted elsewhere.
\begin{theorem}
\label{ch16:theorem:bray-monotonicity}
Let $(M^3,g_0)$ have nonnegative scalar curvature, carry the chosen outer-minimizing horizon, and be harmonically flat at infinity after the standard density reduction. The conformal flow \eqref{ch16:equation:bray-metric-flow}--\eqref{ch16:equation:bray-velocity}, with its minimizing-hull jumps, exists for all $t\geq0$ and satisfies:
\begin{itemize}
\item[(i)] $R_{g_t}\geq0$ outside the instantaneous filled interior;
\item[(ii)] the total horizon area $A(t):=|\Sigma_t|_{g_t}$ is constant;
\item[(iii)] the ADM mass $m(t):=m_{\mathrm{ADM}}(g_t)$ is non-increasing;
\item[(iv)] for $t_2>t_1\geq0$, the surface $\Sigma_{t_2}$ encloses but does not touch $\Sigma_{t_1}$;
\item[(v)] after the natural rescaling, the flow converges to a Schwarzschild exterior, and
\begin{equation}
\label{ch16:equation:bray-terminal-equality}
m(\infty)=\sqrt{\frac{A(0)}{16\pi}}.
\end{equation}
\end{itemize}
\end{theorem}
\begin{proof}
The analytic existence input is separate from the identities used in the Penrose argument. Bray's Theorem 2 and the construction in Sections 3--4 establish the flow and its minimizing-hull jumps; the regularity and separation statements include the outward nesting in part (iv). The remaining assertions follow from computations on smooth intervals and at jumps \cite[Theorem 2 and Sections 3--4]{ch05:Bray2001}.

For part (i), fix a smooth time $t$ and a point $x\in M_t$. Outward nesting implies $x\in M_s$ for every $s<t$. Hence the harmonic equation for $v_s$ applies at $x$ throughout the interval $[0,t]$. Differentiating $u_t=1+\int_0^tv_s\,ds$ at the fixed point $x$ implies
\begin{equation}
\label{ch16:equation:detailed-bray-integrated-harmonic}
\Delta_{g_0}u_t=\int_0^t\Delta_{g_0}v_s\,ds=0
\qquad\text{on }M_t.
\end{equation}
Since $v_t=0$ on the instantaneous boundary and $v_t\to-e^{-t}$ at infinity, the maximum principle implies $-e^{-t}\leq v_t\leq0$. Integrating this inequality and using $u_t=1+\int_0^tv_s\,ds$ yield
\begin{equation*}
u_t-1=\int_0^t v_s\,ds
\geq-\int_0^t e^{-s}\,ds=e^{-t}-1,
\qquad
u_t-1\leq0.
\end{equation*}
Consequently, the exact two-sided bound on a fixed smooth interval is
\begin{equation}
\label{ch16:equation:detailed-bray-factor-bounds}
e^{-t}\leq u_t\leq1.
\end{equation}
The lower bound remains valid for the one-sided exterior problems at jumps. Together with \eqref{ch16:equation:conformal-scalar-3d}, these bounds imply
\begin{equation}
\label{ch16:equation:detailed-bray-scalar-sign}
R_{g_t}=u_t^{-5}\left(-8\Delta_{g_0}u_t+R_{g_0}u_t\right)
=u_t^{-4}R_{g_0}\geq0.
\end{equation}
At a jump, the one-sided exterior problem on the new minimizing-hull domain establishes the same computation and part (i).

For part (ii), both the motion of the surface and the change of the metric must be differentiated. At a smooth time $t$, let $\Phi_s^t$ be a smooth normal variation of $\Sigma_t$ which follows the flow, and set
\begin{equation*}
V_t:=g_t\!\left(\left.\partial_s\Phi_s^t\right|_{s=t},\nu_t\right).
\end{equation*}
Since $g_s=u_s^4g_0$, the first variation of the area element at a fixed point of the moving surface is the sum of the variation of $\Sigma_s$ in the fixed metric $g_t$ and the conformal variation at the fixed surface. Thus
\begin{equation}
\label{ch16:equation:detailed-bray-area-variation}
A'(t)
=\int_{\Sigma_t}
\left(H_{g_t}V_t+4\frac{v_t}{u_t}\right)dA_{g_t}=0.
\end{equation}
Indeed, the first term vanishes because $\Sigma_t$ is $g_t$-minimal, and the second term vanishes because $v_t=0$ on $\Sigma_t$. The factor $4$ follows from $\partial_s(g_s|_{s=t})=4(v_t/u_t)g_t$ and from the two-dimensional trace on $\Sigma_t$.

At a jump, the minimizing-hull construction establishes the one-sided area identity
\begin{equation}
\label{ch16:equation:detailed-bray-jump-area}
A(t^+)=A(t^-).
\end{equation}
For the complete construction, including countably many jumps and the time-discrete estimates, Bray's Theorem 6 and Equations (53)--(74) imply $|\Sigma_t|_{g_t}=A(0)$ after passage to the uniformly controlled limit \cite[Section 5]{ch05:Bray2001}. Together with \eqref{ch16:equation:detailed-bray-area-variation}, this proves part (ii).

For part (iii), the asymptotic velocity expansion is
\begin{equation*}
v_t=-e^{-t}+\frac{c_t}{r}+O(r^{-2}),
\qquad c_t>0,
\end{equation*}
where the strict sign was proved by the Hopf boundary point principle in Subsection \ref{ch16:subsection:conformal-velocity-maximum}. Bray's ADM-flux computation converts this coefficient into the mass derivative. In the notation of the mass--capacity comparison, the derivative is
\begin{equation}
\label{ch16:equation:detailed-bray-mass-derivative}
m'(t)=E(g_t)-2m(t),
\end{equation}
where $E(g_t)$ is the capacity coefficient associated with the harmonically flattened end. The reflection and conformal-compactification construction produces a complete scalar-flat metric whose mass is $m(t)-E(g_t)/2$. The positive mass theorem implies
\begin{equation}
\label{ch16:equation:detailed-bray-pmt-sign}
m(t)-\frac12E(g_t)\geq0
\quad\Longleftrightarrow\quad
E(g_t)-2m(t)\leq0.
\end{equation}
Hence $m'(t)\leq0$ on every smooth interval. At jumps, the one-sided mass values agree because the exterior metric is unchanged at the jump instant and only the minimizing enclosure is replaced. Integrating \eqref{ch16:equation:detailed-bray-mass-derivative} over each smooth interval and adding the null jump increments yields
\begin{equation}
\label{ch16:equation:detailed-bray-mass-integral}
m(t_2)-m(t_1)
=\int_{t_1}^{t_2}\left(E(g_s)-2m(s)\right)ds\leq0
\qquad(t_2>t_1).
\end{equation}
The positive mass theorem enters at this terminal flux comparison. The same proof in Bray's Sections 5--7 includes the time-discrete estimates needed before taking the continuum limit \cite[Theorem 3 and Sections 5--7]{ch05:Bray2001}.

For the terminal statement, Bray's Theorem 4 and Sections 8--12 show that, after the natural rescaling, the flow converges to a Schwarzschild exterior. The total area is unchanged by part (ii); $A(\infty)=A(0)$. For the three-dimensional Schwarzschild exterior with mass $m_\infty$, its horizon has area $16\pi m_\infty^2$. Therefore
\begin{equation}
\label{ch16:equation:detailed-bray-terminal-computation}
A(0)=A(\infty)=16\pi m(\infty)^2,
\qquad
m(\infty)=\sqrt{\frac{A(0)}{16\pi}}.
\end{equation}
Part (v) follows.
\end{proof}

\subsection{The three-dimensional total-area specialization}
\label{ch16:subsection:proof-total-area}
Before combining the smooth area inequality with singular approximation, we examine its three-dimensional conformal mechanism. This calculation also fixes the relation between the total-area constant and the Hawking-mass normalization used above.

\begin{proof}[The Bray mechanism for $\tau>1$, and completion of the full decay range]
The initial decay $\tau>1$ yields
\begin{equation}
\label{ch16:equation:detailed-total-area-scalar-decay}
R_g=O(r^{-\tau-2}),
\qquad \tau+2>3,
\end{equation}
and $R_g\in L^1$. The fixed smooth end satisfies Bray's Definition 21.

For a harmonically flat metric with an outer-minimizing horizon, Theorem \ref{ch16:theorem:bray-monotonicity} establishes the exact mass--area chain
\begin{equation}
\label{ch16:equation:detailed-total-area-flow-chain}
\begin{aligned}
m=m(0)
&\geq\lim_{t\to\infty}m(t)\\
&=\sqrt{\frac{A(\infty)}{16\pi}}
=\sqrt{\frac{A(0)}{16\pi}}.
\end{aligned}
\end{equation}
The inequality follows from mass monotonicity, while the two equalities use the Schwarzschild terminal limit and area conservation, respectively.

For a general asymptotically flat metric, Bray's Theorem 18 extends the flow existence, area conservation, and mass monotonicity to this class. Inequality (226) in Section 13 then yields
\begin{equation}
\label{ch16:equation:detailed-total-area-general-time}
m(t)\geq\sqrt{\frac{A(t)}{16\pi}}
\qquad(t\geq0).
\end{equation}
Its proof uses Lemma 1 to make a hypothetical counterexample harmonically flat with arbitrarily small changes in mass and area, and then applies the harmonically flat terminal theorem. Setting $t=0$ in \eqref{ch16:equation:detailed-total-area-general-time} proves \eqref{ch16:equation:penrose-total-area-3d} for the total area of all components. Bray's Theorem 19 records the same conclusion for a complete asymptotically flat exterior whose boundary is an outer-minimizing horizon \cite[Theorems 1, 18, and 19 and Section 13]{ch05:Bray2001}.

If equality holds, the right derivative of $m(t)$ at $t=0$ vanishes. Equation (227) in Bray's Section 13 implies $E(\Sigma^+(0),g)=2m$. The equality case of his Theorem 9 then identifies the exterior of $\Sigma^+(0)$ with a Schwarzschild exterior and identifies that surface with its outermost horizon. Conversely, the Schwarzschild identity $A=16\pi m^2$ yields equality by direct substitution. This establishes both the three-dimensional inequality and its rigidity assertion.

For $1/2<\tau\leq1$ in dimension three, Bi--Zhu's Theorem 1.2 applies with the same asymptotic exponent. Its almost-minimizing, outermost-enclosure, regular-minimality, and $C^{2,\eta}$-extension assumptions coincide with those of Theorem \ref{ch16:theorem:penrose-total-area}. Consequently, \eqref{ch16:equation:penrose-total-area-3d} and its Schwarzschild equality characterization hold throughout this range. The Bray computation above explains the conformal-flow mechanism within its native decay regime.
\end{proof}

\subsection{Comparison of the two monotone quantities}
\label{ch16:subsection:two-flow-comparison}
The inverse-flow and conformal-flow proofs use different monotonicity principles. For inverse mean curvature flow, the mass behavior is
\begin{equation*}
\text{expanding surfaces}\quad\Longrightarrow\quad
m_H(\Sigma_t)\text{ is non-decreasing, }\quad
\lim_{t\to\infty}m_H(\Sigma_t)\leq m_{\mathrm{ADM}},
\end{equation*}
while the area grows exponentially. For the conformal flow, the corresponding behavior is
\begin{equation*}
\text{changing metrics}\quad\Longrightarrow\quad
m(t)\searrow m(\infty),
\qquad A(t)=A(0).
\end{equation*}
The first proof starts with the sharp quasi-local mass and propagates it outward. The second starts with total mass and removes geometric excess until the Schwarzschild model remains. Both use nonnegative scalar curvature, but only the second directly controls the sum of all horizon-component areas.

\subsection{Higher-dimensional scope}
\label{ch16:subsection:higher-dimensional-scope}
Dimensional extension changes both the conformal exponent and the normalization of the model mass.
For the $n$-dimensional Schwarzschild slice
\begin{equation*}
g=\left(1-\frac{\mu}{r^{n-2}}\right)^{-1}dr^2+r^2g_{\mathbb S^{n-1}},
\end{equation*}
the horizon satisfies $r_h^{n-2}=\mu$. Hence
\begin{equation*}
|\Sigma|=\omega_{n-1}r_h^{n-1}
=\omega_{n-1}\mu^{(n-1)/(n-2)},
\qquad m_{\mathrm{ADM}}=\frac\mu2.
\end{equation*}
Eliminating $\mu$ establishes the exact irreducible mass
\begin{equation}
\label{ch16:equation:higher-dimensional-irreducible-mass}
m_{\mathrm{irr}}
=\frac12\left(\frac{|\Sigma|}{\omega_{n-1}}\right)^{(n-2)/(n-1)}.
\end{equation}
This reduces to $\sqrt{|\Sigma|/(16\pi)}$ when $n=3$, since $\omega_2=4\pi$. The conformal Laplacian becomes
\begin{equation*}
L_gU=\Delta_gU-\frac{n-2}{4(n-1)}R_gU,
\qquad \widetilde g=U^{4/(n-2)}g.
\end{equation*}

\begin{lemma}
\label{ch16:lemma:detailed-isotropic-schwarzschild}
For $a>0$ and $n\geq3$, consider
\begin{equation}
\label{ch16:equation:detailed-isotropic-schwarzschild}
g_a:=\left(1+a r^{2-n}\right)^{4/(n-2)}g_{\mathrm{euc}},
\qquad
r_h:=a^{1/(n-2)}.
\end{equation}
The sphere $\{r=r_h\}$ is minimal and outermost, and the ADM mass, horizon area, and irreducible mass satisfy
\begin{equation}
\label{ch16:equation:detailed-isotropic-schwarzschild-mass-area}
m_{\mathrm{ADM}}(g_a)=2a,
\qquad
A_h=\omega_{n-1}r_h^{n-1}2^{2(n-1)/(n-2)},
\qquad
\mathcal I_n(A_h)=2a.
\end{equation}
\end{lemma}
\begin{proof}
The conformal factor is $u=1+a r^{2-n}$. To compute its mass directly, write $h:=u^{4/(n-2)}$. Then
\begin{equation}
\label{ch16:equation:detailed-isotropic-direct-mass-expansion}
h=1+\frac{4a}{n-2}r^{2-n}+O(r^{1-n}),
\qquad
h'=-4ar^{1-n}+O(r^{-n}).
\end{equation}
For $g_a=h\,g_{\mathrm{euc}}$, the ADM integrand is $(1-n)h'$. Definition \ref{ch16:defn:adm-mass} implies
\begin{equation}
\label{ch16:equation:detailed-isotropic-direct-mass-flux}
\begin{aligned}
m_{\mathrm{ADM}}(g_a)
&=\admnormalization\lim_{r\to\infty}
\int_{S_r}(1-n)h'\,dA\\
&=\admnormalization\,4(n-1)a\omega_{n-1}
=2a.
\end{aligned}
\end{equation}
For the area profile, we use $t=\log r$ and $v(t)=1+a e^{-(n-2)t}$. Its function $q$ is
\begin{equation}
\label{ch16:equation:detailed-isotropic-q}
q=v'+\kappa_nv
=-(n-2)a e^{-(n-2)t}
+\frac{n-2}{2}\left(1+a e^{-(n-2)t}\right)
=\kappa_n\left(1-a e^{-(n-2)t}\right).
\end{equation}
Thus $q(t)<0$ for $t<t_h$. Similarly we have $q(t)>0$ for $t>t_h$. At the horizon we have $q(t_h)=0$. To compute the mean curvature directly, set $F=r u^{1/\kappa_n}$. Its area is $\omega_{n-1}F^{n-1}$, and its mean curvature is
\begin{equation}
\label{ch16:equation:detailed-isotropic-direct-H}
H=(n-1)u^{-1/\kappa_n}\frac{F'}F
=\frac{n-1}{\kappa_n}e^{-t}v^{-n/(n-2)}q.
\end{equation}
Hence the horizon is minimal and the exterior spheres are strictly mean convex. Moreover, the unit field $\nu=u^{-1/\kappa_n}\partial_r$ has divergence $H$. For every exterior competitor $F$ with $F\subset E$, set $D:=E\setminus F$. The Gauss--Green formula, with the inward flux $-A_h$ on the horizon and the outward flux bounded by $P_{g_a}(F)$, yields
\begin{equation}
\label{ch16:equation:detailed-isotropic-direct-calibration}
0\leq\int_D H\,dV_{g_a}\leq P_{g_a}(F)-A_h.
\end{equation}
Equality forces $D$ to have zero measure because $H>0$. Thus $\{r=r_h\}$ is its own unique, and outermost, minimizing enclosure.

At the horizon, the parameters satisfy $a r_h^{2-n}=1$ and $u(r_h)=2$. Since the induced metric on $S_{r_h}$ is
\begin{equation*}
u(r_h)^{4/(n-2)}r_h^2g_{\mathbb S^{n-1}}
=2^{4/(n-2)}r_h^2g_{\mathbb S^{n-1}},
\end{equation*}
its area is
\begin{equation}
\label{ch16:equation:detailed-isotropic-horizon-area}
A_h=\omega_{n-1}r_h^{n-1}2^{2(n-1)/(n-2)}.
\end{equation}
The irreducible-mass functional satisfies
\begin{equation}
\label{ch16:equation:detailed-isotropic-irreducible-computation}
\begin{aligned}
\mathcal I_n(A_h)
&=\frac12\left(r_h^{n-1}2^{2(n-1)/(n-2)}\right)^{(n-2)/(n-1)}\\
&=\frac12r_h^{n-2}2^2
=2r_h^{n-2}=2a.
\end{aligned}
\end{equation}
The computation implies \eqref{ch16:equation:detailed-isotropic-schwarzschild-mass-area}. In particular, the arbitrary-dimensional normalization is consistent with the three-dimensional identities $r_h=m/2$ and $A_h=16\pi m^2$, and $m_{\mathrm{ADM}}=m$.
\end{proof}

Bray--Lee extended the conformal-flow proof to dimensions $n<8$ \cite{ch05:BrayLee2009}. Bi--Zhu subsequently removed this dimensional restriction for the almost-minimizing Caccioppoli boundaries in their Theorem 1.2 \cite{ch16:BiZhu2026}. Theorem \ref{ch16:theorem:penrose-total-area} records precisely this arbitrary-dimensional input, and its smooth three-dimensional case is \eqref{ch16:equation:penrose-total-area-3d}. By contrast, the inverse-flow proof above uses Gauss--Bonnet on two-dimensional surfaces and remains specifically three-dimensional. The weighted harmonic-coordinate identities and exponential mass-scaling laws developed in Sections \ref{ch16:section:nonnegativity-proof}--\ref{ch16:section:functional-multiscale} are formulated independently for every $n\geq3$.

\subsection{Relation to the spacetime conjecture}
\label{ch16:subsection:spacetime-scope}
For general initial data $(M,g,K)$, the dominant energy condition is $\mu\geq|J|$, and an apparent horizon satisfies a null-expansion equation involving both $H$ and $\operatorname{tr}_\Sigma K$. The geometric setting is a Riemannian metric with $R_g\geq0$ and a minimal outermost boundary; time symmetry provides the connection with spacetime initial data. Jang-equation reductions and spacetime harmonic functions provide related but distinct frameworks \cite{ch16:BrayKhuri2010,ch15:BHKKZ23}.

\section{Singular Metrics and Penrose Limits}
\label{ch16:section:singular-pmt}
The singularities are treated with the double-layer exponential cutoff of Definition \ref{ch16:defn:double-layer-exponential-truncation}. Some weak regularization branches permit negative Ricci contributions of order $\epsilon$, whereas others retain only scalar-curvature or integrated-defect control. On a fixed compact core, the negative curvature contribution is confined to the singular layer and cutoff collar; on the end, an integrable Gaussian estimate controls the corresponding error. The diagonal limit $\epsilon_j\to0$ and $R_j\to\infty$ is used in the Bochner and Penrose limiting arguments.
\subsection{Analytic Framework for Singular Manifolds}
\label{ch16:subsection:analytic-framework-singularities}
A common background metric and a fixed smooth regularization underlie the singular limits in this section.

\begin{definition}\label{ch16:defn:regularized-metric}
Let $\delta$ be a fixed smooth background metric agreeing with the Euclidean metric on the asymptotic end. On $M^n\setminus\mathcal S$, define
\begin{equation}\label{ch16:equation:reg-metric}
g_{\epsilon,R}=\psi_{\epsilon,R}^2g+(1-\psi_{\epsilon,R}^2)\delta.
\end{equation}
Since $\psi_{\epsilon,R}=0$ on a neighborhood of $\mathcal S$, we extend $g_{\epsilon,R}$ across $\mathcal S$ by $\delta$ in the original smooth structure of $M$.
\end{definition}
\begin{remark}\label{ch16:remark:background-delta-domain}
Let $\delta$ be a smooth complete background metric on $M^n$ equal to the Euclidean metric on the asymptotic end. Continuity on compact sets and asymptotic flatness yield constants $0<c_0\le C_0$ such that $c_0\delta\le g\le C_0\delta$ globally. Since $0\le\psi_{\epsilon,R}\le1$, the convex combination satisfies
\begin{equation*}
\min\{1,c_0\}\delta\le g_{\epsilon,R}\le\max\{1,C_0\}\delta.
\end{equation*}
Consequently, every regularized metric is complete. The regularized metrics below are globally smooth once the truncation vanishes on a neighborhood of $\mathcal S$; the cutoff transitions glue smoothly, and the metric equals $\delta$ on that neighborhood.
\end{remark}

\subsection{A Criterion for Harmonic Compactness}
Singular approximation requires convergence away from the singular set before any curvature identity can be passed to the limit. Harmonic compactness reduces this issue to uniform local energy and a fixed end normalization; weighted global energy then supplies the local bounds on every regular compact region.

On the asymptotic end, Definition \ref{ch16:defn:regularized-metric} yields $g_{\epsilon,R}-\delta=\psi_{\epsilon,R}^2(g-\delta)$. Thus every regularized metric is asymptotically flat in the original fixed chart, and all end expansions below are written in that chart. The modified harmonic functions are normalized as in Proposition \ref{ch16:proposition:modified-harmonic-existence}, with leading term $x_i$ at infinity.

We use the following form of Lemma 8.4 of the first paper.
\begin{lemma}\label{ch16:lemma:harmonic-compactness-criterion}
Let $g_{\epsilon,R}$ be a regularized family as in \eqref{ch16:equation:reg-metric}. Suppose that for every compact subset $A\subset M^n\setminus\mathcal S$ there exist a neighborhood $U_A\Subset M^n\setminus\mathcal S$ and a constant $C_A>0$ such that, for all sufficiently small $\epsilon$ and all sufficiently large $R$:
\begin{equation}\label{ch16:equation:uniform-local-harmonic-bound}
\|u_{i,\epsilon,R}\|_{L^2(U_A)}+\|\nabla_{g_{\epsilon,R}}u_{i,\epsilon,R}\|_{L^2(U_A)}\leq C_A.
\end{equation}
Suppose, in addition, that on the fixed end the functions obey
\begin{equation}\label{ch16:equation:uniform-end-normalization}
u_{i,\epsilon,R}=x_i+o(r),\qquad
\nabla_{g_{\epsilon,R}}u_{i,\epsilon,R}=e_i+o(1),
\qquad r\to\infty,
\end{equation}
uniformly along the parameters under consideration. Then the family admits a double subsequence converging in $C^{1,\alpha}_{\mathrm{loc}}(M^n\setminus\mathcal S)$ for some $\alpha>0$ and weakly in $W^{2,2}_{\mathrm{loc}}(M^n\setminus\mathcal S)$ to harmonic limit functions satisfying
\begin{equation}
\label{ch16:equation:harmonic-compactness-original-end-limit}
u_i=x_i+o(r),
\qquad
\nabla_gu_i=e_i+o(1),
\qquad r\to\infty.
\end{equation}
\end{lemma}
\begin{proof}
Fix a double sequence with $\epsilon_j\to0$ and $R_j\to\infty$. On every fixed compact subset of $M\setminus\mathcal S$, the inner cutoffs eventually equal one and the outer cutoff tends to one in every local $C^k$ norm. The uniform local $H^1$ hypothesis and interior elliptic estimates give higher local Sobolev bounds. Morrey embedding, weak $W^{2,2}$ compactness, and a compact-exhaustion diagonal argument establish the stated local convergence. Passage to the limit in the weak harmonic equation proves $\Delta_gu_i=0$ on $M\setminus\mathcal S$.

Uniformity in \eqref{ch16:equation:uniform-end-normalization} means that for every $\vartheta>0$ there is $r_\vartheta$, independent of $j$, such that
\begin{equation*}
|u_{i,\epsilon_j,R_j}-x_i|\leq\vartheta r,
\qquad
|\nabla_{g_{\epsilon_j,R_j}}u_{i,\epsilon_j,R_j}-e_i|\leq\vartheta
\qquad(r\geq r_\vartheta).
\end{equation*}
At each fixed point outside the corresponding ball, the local $C^1$ convergence and the local smooth convergence of the metrics pass these estimates to $u_i$. Taking the upper limit as $j\to\infty$ and then letting $\vartheta\to0$ proves \eqref{ch16:equation:harmonic-compactness-original-end-limit}.
\end{proof}

For the diagonal arguments, the local bounds are combined with uniform end asymptotics and uniform core energy control.
\begin{definition}\label{ch16:defn:uniform-harmonic-compactness}
The regularized family \eqref{ch16:equation:reg-metric} is said to satisfy the \textit{uniform harmonic compactness hypothesis} if its modified harmonic functions $u_{i,\epsilon,R}$, normalized by $u_{i,\epsilon,R}(p_0)=0$ at a fixed base point $p_0\in M^n\setminus\mathcal S$ and expressed in the fixed asymptotic chart, obey the following three conditions with constants independent of $\epsilon$ and $R$:
\begin{itemize}
\item[(a)] the uniform quantitative end asymptotics: there exist $s>(n-2)/2$ and $0<\eta<s-(n-2)/2$ such that, uniformly in $\epsilon$ and $R$:
\begin{equation}\label{ch16:equation:uniform-end-asymptotics-def}
\begin{aligned}
u_{i,\epsilon,R}&=x_i+c_{i,\epsilon,R}+O(r^{1-s+\eta}),\\
\nabla_{g_{\epsilon,R}}u_{i,\epsilon,R}
&=e_i+O(r^{-s+\eta}),\\
\nabla_{g_{\epsilon,R}}^2u_{i,\epsilon,R}
&=O(r^{-s-1+\eta})\qquad (r\to\infty);
\end{aligned}
\end{equation}
where $\sup_{\epsilon,R,i}|c_{i,\epsilon,R}|<\infty$.
\item[(b)] the uniform local bounds \eqref{ch16:equation:uniform-local-harmonic-bound} on a fixed neighborhood of every compact subset of $M^n\setminus\mathcal S$;
\item[(c)] the uniform energy bound
\begin{equation}\label{ch16:equation:uniform-core-energy}
\int_{\widetilde K}\sum_{i=1}^n|\nabla_{g_{\epsilon,R}}u_{i,\epsilon,R}|^2\,dV_{g_{\epsilon,R}}\le C
\end{equation}
on a fixed compact neighborhood $\widetilde K$ of $K\cup\mathcal S$.
\end{itemize}
\end{definition}
\begin{remark}\label{ch16:remark:uniform-compactness-constants}
The bounded additive constants make the end expansion compatible with the fixed-basepoint normalization; they leave gradients, Hessians, and fluxes unchanged. Equivalently, one may replace $x_i$ by $x_i-x_i(p_0)$ in the expansion and adjust $c_{i,\epsilon,R}$ accordingly. These uniform expansions pass to $u_i=x_i+c_i+o(r)$ and $\nabla_gu_i=e_i+o(1)$ along every convergent diagonal subsequence.
\end{remark}
Interior regularity upgrades local energy to higher Sobolev compactness while preserving the normalization of the limiting harmonic functions.
We use the following form of Lemma 8.9 of the first paper.
\begin{lemma}\label{ch16:lemma:local-compactness-regularized-harmonic}
Assume the uniform harmonic compactness hypothesis of Definition \ref{ch16:defn:uniform-harmonic-compactness}. For every compact subset $A\subset M^n\setminus\mathcal S$ and every $p<\infty$, the functions $u_{i,\epsilon,R}$ are bounded in $W^{2,p}(A)$, uniformly for all sufficiently small $\epsilon$ and all sufficiently large $R$. Every double sequence has a subsequence converging in $C^{1,\alpha}_{\mathrm{loc}}(M^n\setminus\mathcal S)$ for some $\alpha>0$ and weakly in $W^{2,2}_{\mathrm{loc}}(M^n\setminus\mathcal S)$ to harmonic functions on $M^n\setminus\mathcal S$. After passage to a further subsequence, the limits satisfy $u_i=x_i+c_i+o(r)$ and $\nabla_gu_i=e_i+o(1)$ in the original chart for some constants $c_i\in\mathbb R$.
\end{lemma}
\begin{proof}
On every compact subset of $M\setminus\mathcal S$, the harmonic equations have smooth uniformly elliptic coefficients with parameter-independent bounds. The local $H^1$ hypothesis and elliptic estimates imply uniform $W^{2,p}$ bounds on each smaller compact subset. Choosing $p>n$ and using Morrey embedding yields compactness in $C^{1,\alpha}$; the $W^{2,2}$ bounds simultaneously yield weak subsequential convergence. A compact exhaustion and diagonal extraction produce the stated local convergence, and the weak harmonic equations pass to the limit.

For the end normalization, we subtract the bounded constants $c_{i,\epsilon,R}$ from $u_{i,\epsilon,R}-x_i$. The resulting functions satisfy the uniform $o(r)$ and $o(1)$ hypotheses of Lemma \ref{ch16:lemma:harmonic-compactness-criterion}. A further subsequence makes the constants converge to $c_i$, and that lemma establishes the asserted end expansion.
\end{proof}

\begin{definition}\label{ch16:defn:singular-layer-flux-condition}
A regularized family satisfies the singular-layer flux condition if
\begin{equation}
\label{ch16:equation:singular-layer-flux-condition}
\lim_{\epsilon\to0}\limsup_{R\to\infty}\int_{\mathcal H_{2\epsilon}}\chi_\epsilon\,
\big|\big\langle\nabla_{g_{\epsilon,R}}\chi_\epsilon,\nabla_{g_{\epsilon,R}}f_{\epsilon,R}\big\rangle_{g_{\epsilon,R}}\big|\,dV_{g_{\epsilon,R}}=0,
\quad f_{\epsilon,R}:=\sum_i|\nabla_{g_{\epsilon,R}}u_{i,\epsilon,R}|^2;
\end{equation}

\end{definition}

\subsection{Diagonal Bochner Error Estimates}
\label{ch16:section:diagonal-bochner-errors}
The remaining errors have distinct geometric locations: the outer Gaussian region, the singular layer, and the boundary-flux replacement. We estimate the three terms in their respective geometric regimes before selecting a diagonal sequence.
We use the following form of Lemma 8.11 of the first paper.
\begin{lemma}\label{ch16:lemma:diagonal-bochner-error-decomposition}
Let $g_{\epsilon,R}$ be a regularized family satisfying the uniform harmonic compactness hypothesis of Definition \ref{ch16:defn:uniform-harmonic-compactness}. For the truncated Bochner identity one may write
\begin{equation*}
E_{\epsilon,R}=E^{\infty}_{\epsilon,R}+E^{\mathcal S}_{\epsilon,R}+E^{\partial}_{\epsilon,R},
\end{equation*}
where $E^\infty_{\epsilon,R}$ arises from the infinity-truncation region; the term $E^{\mathcal S}_{\epsilon,R}$ arises from the singular layer $\mathcal H_{2\epsilon}$; the last term $E^\partial_{\epsilon,R}$ measures the error caused by replacing the truncated boundary flux by the ADM flux. Moreover:
\begin{enumerate}
\item $E^\infty_{\epsilon,R}\to0$ as $R\to\infty$, uniformly in $\epsilon$;
\item $\lim_{\epsilon\to0}\limsup_{R\to\infty}|E^{\mathcal S}_{\epsilon,R}|=0$ under \eqref{ch16:equation:singular-layer-flux-condition};
\item $E^\partial_{\epsilon,R}=o(1)$ as $R\to\infty$ for each fixed $\epsilon$.
\end{enumerate}
\end{lemma}
\begin{proof}
We apply Lemma \ref{ch16:lemma:multi-layer-error-additive} with one inner layer and write the truncation error as the outer, singular-layer, and boundary contributions. The uniform end expansion controls $\nabla f_{\epsilon,R}$ in $L^2$ on the outer cutoff support. Consequently, Cauchy--Schwarz and Lemma \ref{ch16:lemma:general-exponent-estimates} establish the uniform outer bound $O(R^{-3/4})$. The singular-layer term tends to zero in the iterated sense precisely by \eqref{ch16:equation:singular-layer-flux-condition}.

For each fixed $\epsilon$, Lemma \ref{ch16:lemma:multi-layer-error-additive} with $\alpha=3$ and $a_R=1-R^{-3}$ yields the fixed-$R$ exhaustion limit $E^\partial_{\epsilon,R}\to(1-a_R^2)\admfactor\,m_{\mathrm{ADM}}(g_{\epsilon,R})=\admfactor\,a_R^2(1-a_R^2)m_{\mathrm{ADM}}(g)=O(R^{-3})$, uniformly in $\epsilon$. The subsequent limit $R\to\infty$ proves the boundary assertion and completes the decomposition.
\end{proof}
The error decomposition yields the following diagonal selection.
We use the following form of Lemma 8.16 of the first paper.
\begin{lemma}\label{ch16:lemma:diagonal-subsequence-selection}
Suppose that Lemma \ref{ch16:lemma:diagonal-bochner-error-decomposition} and the iterated singular-layer flux condition of Definition \ref{ch16:defn:singular-layer-flux-condition} hold. Then there exist $\epsilon_j\to0$ and $R_j\to\infty$ such that
\begin{equation*}
E_{\epsilon_j,R_j}\to0.
\end{equation*}
\end{lemma}

\begin{proof}
Put
\begin{equation*}
a(\epsilon):=\limsup_{R\to\infty}|E^{\mathcal S}_{\epsilon,R}|.
\end{equation*}
The iterated singular-layer condition says that $a(\epsilon)\to0$ as $\epsilon\to0$. For each $j\geq1$, first choose $\epsilon_j\in(0,1/j)$ such that $a(\epsilon_j)<1/j$. By the definition of the upper limit, there is $R_{j,1}$ such that
\begin{equation}
\label{ch16:equation:detailed-diagonal-inner-eventual}
|E^{\mathcal S}_{\epsilon_j,R}|<a(\epsilon_j)+\frac1j
\qquad(R\geq R_{j,1}).
\end{equation}
The uniform outer estimate in Lemma \ref{ch16:lemma:diagonal-bochner-error-decomposition} implies $R_{j,2}$ such that
\begin{equation}
\label{ch16:equation:detailed-diagonal-outer-eventual}
|E^\infty_{\epsilon_j,R}|<\frac1j
\qquad(R\geq R_{j,2}),
\end{equation}
and the boundary-replacement estimate at the now fixed $\epsilon_j$ implies $R_{j,3}$ such that
\begin{equation}
\label{ch16:equation:detailed-diagonal-boundary-eventual}
|E^\partial_{\epsilon_j,R}|<\frac1j
\qquad(R\geq R_{j,3}).
\end{equation}
Choose any
\begin{equation}
\label{ch16:equation:detailed-diagonal-R-choice}
R_j\geq\max\{j,R_{j,1},R_{j,2},R_{j,3}\}.
\end{equation}
Each $R_j$ may be chosen arbitrarily large, subject only to the three lower bounds above. The decomposition of the total error and the triangle inequality yield
\begin{equation}
\label{ch16:equation:detailed-diagonal-total-error}
\begin{aligned}
|E_{\epsilon_j,R_j}|
&\leq|E^\infty_{\epsilon_j,R_j}|
+|E^{\mathcal S}_{\epsilon_j,R_j}|
+|E^\partial_{\epsilon_j,R_j}|\\
&<\frac1j+a(\epsilon_j)+\frac1j+\frac1j
<\frac4j.
\end{aligned}
\end{equation}
It follows that $\epsilon_j\to0$ and $R_j\to\infty$, while the total error $E_{\epsilon_j,R_j}$ tends to zero.
\end{proof}

Finally, the compactly supported inner cutoff is supported away from the fixed asymptotic chart. Combining the outer Gaussian estimate with the following mass-continuity theorem establishes the fixed-chart limit used throughout the Penrose diagonal argument.
We use the following form of Theorem 8.19 of the first paper.
\begin{theorem}\label{ch16:theorem:adm-mass-well-defined-singular}
Let $(M^n,g)$ satisfy Definition \ref{ch16:defn:singular-asymptotically-flat-general}, and let $g_{\epsilon,R}$ be the regularized metrics of Definition \ref{ch16:defn:regularized-metric}. In the fixed asymptotic chart of that definition, the ADM flux of $(M^n,g)$ converges and
\begin{equation*}
m_{\mathrm{ADM}}(g)=\lim_{R\to\infty}m_{\mathrm{ADM}}(g_{\epsilon,R}),
\end{equation*}
uniformly in $\epsilon$.
\end{theorem}

\begin{proof}
The hypotheses of Definition \ref{ch16:defn:singular-asymptotically-flat-general} include the smooth fixed-end decay $\tau>(n-2)/2$ and scalar-curvature integrability on the regular domain. Bartnik's mass-existence theorem applies to the fixed smooth end and proves convergence of the ADM flux of $g$ \cite[Proposition 4.1 and Theorem 4.2]{ch15:Bartnik1986}.

On that end, every compactly supported inner cutoff is identically one, and Definition \ref{ch16:defn:regularized-metric} reduces to the outer factor $\varphi_R$. Theorem \ref{ch16:theorem:series-ii-mass-law} with $\alpha=3$ implies the pointwise-in-$R$ identity
\begin{equation}
\label{ch16:equation:detailed-singular-mass-continuity-proof}
m_{\mathrm{ADM}}(g_{\epsilon,R})
=(1-R^{-3})^2m_{\mathrm{ADM}}(g).
\end{equation}
The right side contains no $\epsilon$. Thus
\begin{equation*}
\sup_{\epsilon}
\left|m_{\mathrm{ADM}}(g_{\epsilon,R})-m_{\mathrm{ADM}}(g)\right|
=\left|(1-R^{-3})^2-1\right|
\left|m_{\mathrm{ADM}}(g)\right|
\longrightarrow0.
\end{equation*}
The display establishes the limit and its uniformity in $\epsilon$. On the original smooth asymptotic end, Bartnik's theorem also provides coordinate invariance.
\end{proof}

\begin{remark}\label{ch16:remark:singular-chart-scope}
All singular mass statements use the fixed smooth asymptotic chart in Definition \ref{ch16:defn:singular-asymptotically-flat-general}. On that smooth end, convergence and coordinate invariance follow from the exterior-annulus calculation and Bartnik's theorem \cite[Proposition 4.1 and Theorem 4.2]{ch15:Bartnik1986}. The ADM mass entering the singular closure is a coordinate-invariant quantity of the smooth end.
\end{remark}

\subsection{Arbitrary-Dimensional Singular Penrose Limits}
\label{ch16:subsection:singular-penrose-nd}
The proof of Theorem \ref{ch16:theorem:singular-penrose-nd} separates the regularized geometric inequality from the two numerical limits in the mass and area hypotheses.

\begin{proof}
For each $k$, write $m_k=m_{\mathrm{ADM}}(g_k)$ and $A_k=\mathcal H^{n-1}_{g_k}(\Sigma_k)$. The hypothesis \hyperref[ch16:hyp:geometric-admissibility]{H2} verifies the scalar-curvature, boundary, extension, and outermost-enclosure assumptions of Theorem \ref{ch16:theorem:penrose-total-area}. At every fixed $k$, that theorem yields
\begin{equation}
\label{ch16:equation:nd-regularized-penrose-chain}
m_k\geq\mathcal I_n(A_k)
=\frac12\left(\frac{A_k}{\omega_{n-1}}\right)^{(n-2)/(n-1)}.
\end{equation}
The resulting fixed-parameter chain is \eqref{ch16:equation:nd-regularized-penrose-chain}.

The two numerical limits can be applied successively to the fixed-parameter inequality. Fix $\eta>0$. By the mass convergence in \hyperref[ch16:hyp:mass-area-convergence]{H3}, there is $K_\eta^{(1)}$ such that
\begin{equation}
\label{ch16:equation:detailed-nd-mass-epsilon}
m_k\leq m_{\mathrm{ADM}}(g)+\eta
\qquad(k\geq K_\eta^{(1)}).
\end{equation}
For the area term, suppose first that $A>0$. The function $\mathcal I_n$ is locally Lipschitz near $A$. Thus there are a neighborhood $U_A$ and a constant $L_A$ such that
\begin{equation}
\label{ch16:equation:detailed-nd-area-lipschitz}
|\mathcal I_n(B)-\mathcal I_n(A)|
\leq L_A|B-A|
\qquad(B\in U_A).
\end{equation}
Since $A_k\to A$, there is $K_\eta^{(2)}$ such that $A_k\in U_A$ and
\begin{equation}
\label{ch16:equation:detailed-nd-area-epsilon}
\mathcal I_n(A_k)\geq\mathcal I_n(A)-\eta
\qquad(k\geq K_\eta^{(2)}).
\end{equation}
When $A=0$, continuity at the origin and $\mathcal I_n(0)=0$ establish the same conclusion directly.

For $k\geq\max\{K_\eta^{(1)},K_\eta^{(2)}\}$, the fixed-parameter chain \eqref{ch16:equation:nd-regularized-penrose-chain} implies
\begin{equation}
\label{ch16:equation:detailed-nd-epsilon-chain}
m_{\mathrm{ADM}}(g)+\eta
\geq m_k
\geq\mathcal I_n(A_k)
\geq\mathcal I_n(A)-\eta.
\end{equation}
It follows that \begin{equation*}
m_{\mathrm{ADM}}(g)\geq\mathcal I_n(A)-2\eta.
\end{equation*}
Letting $\eta\to0$ proves \eqref{ch16:equation:singular-penrose-nd}. Equivalently, the continuity of $\mathcal I_n$ and the two limits in \hyperref[ch16:hyp:mass-area-convergence]{H3} may be applied directly to \eqref{ch16:equation:nd-regularized-penrose-chain}; the preceding inequalities make that operation explicit.

For the double-layer family \eqref{ch16:equation:general-multiscale-metric} in the fixed asymptotic chart, Theorem \ref{ch16:theorem:series-ii-mass-law} and \eqref{ch16:equation:series-ii-fixed-mass-law} establish the exact identity
\begin{equation}
\label{ch16:equation:detailed-nd-double-layer-mass}
m_{\mathrm{ADM}}(g_{\vec\epsilon_j,R_j;\alpha})
=(1-R_j^{-\alpha})^2m_{\mathrm{ADM}}(g).
\end{equation}
Since $(1-R_j^{-\alpha})^2\to1$ whenever $R_j\to\infty$, the mass part of \hyperref[ch16:hyp:mass-area-convergence]{H3} holds with arbitrary inner scales. Geometric admissibility in \hyperref[ch16:hyp:geometric-admissibility]{H2} and area convergence in \eqref{ch16:equation:hyp-area-convergence} then supply the two remaining inputs.
\end{proof}

For Theorem \ref{ch16:theorem:singular-capacity-nd}, Bi--Zhu's mass--capacity proposition supplies the fixed-parameter inequality, while \hyperref[ch16:hyp:capacity-convergence]{H4} controls the limiting step.

\begin{proof}
For each $k$, \hyperref[ch16:hyp:geometric-admissibility]{H2} supplies a smooth complete asymptotically flat exterior with nonnegative scalar curvature, an almost-minimizing Caccioppoli boundary whose regular part is minimal, the outermost minimizing-enclosure property, and a $C^{2,\eta_k}$ extension across the boundary. These are precisely the hypotheses under which Bi--Zhu's Proposition 3.6 applies. Its mass--capacity inequality implies
\begin{equation}
\label{ch16:equation:detailed-capacity-fixed-chain}
m_k\geq c_k
\qquad(k\geq1).
\end{equation}
The local tangent-cone and regularity inputs used in that proposition follow from the stated extension and almost-minimizing hypotheses \cite[Proposition 3.6]{ch16:BiZhu2026}.

Fix $\eta>0$. By \hyperref[ch16:hyp:capacity-convergence]{H4}, there is $K_\eta$ such that, simultaneously for all $k\geq K_\eta$, we obtain \begin{equation}
\label{ch16:equation:detailed-capacity-epsilon-inputs}
m_k\leq m_{\mathrm{ADM}}(g)+\eta
\end{equation}
and
\begin{equation}
\label{ch16:equation:detailed-capacity-epsilon-c}
c_k\geq\mathfrak c-\eta.
\end{equation}
The fixed-parameter chain \eqref{ch16:equation:detailed-capacity-fixed-chain} implies
\begin{equation}
\label{ch16:equation:detailed-capacity-epsilon-chain}
m_{\mathrm{ADM}}(g)+\eta
\geq m_k
\geq c_k
\geq\mathfrak c-\eta.
\end{equation}
Hence, the preceding chain yields
\begin{equation*}
m_{\mathrm{ADM}}(g)+2\eta\geq\mathfrak c.
\end{equation*}
Letting $\eta\to0$ proves \eqref{ch16:equation:singular-capacity-nd}. The final step uses the mass and capacity limits in \hyperref[ch16:hyp:capacity-convergence]{H4}, whereas the area-based argument uses the area convergence in \hyperref[ch16:hyp:mass-area-convergence]{H3}.
\end{proof}

Uniform harmonic compactness also establishes the following harmonic-frame limit.

\begin{proposition}
\label{ch16:proposition:quantitative-closure-estimates}
Assume \hyperref[ch16:hyp:singular-setting]{H1}--\hyperref[ch16:hyp:mass-area-convergence]{H3}. If $A>0$ and $A_k$ lies in a fixed compact neighborhood of $A$, then there is a constant $L_A$ such that
\begin{equation}
\label{ch16:equation:quantitative-area-closure-estimate}
m_{\mathrm{ADM}}(g)-\mathcal I_n(A)
\geq-|m_k-m_{\mathrm{ADM}}(g)|-L_A|A_k-A|
\end{equation}
for every sufficiently large $k$. Under the hypotheses of Theorem \ref{ch16:theorem:singular-capacity-nd}, the corresponding capacity estimate is
\begin{equation}
\label{ch16:equation:quantitative-capacity-closure-estimate}
m_{\mathrm{ADM}}(g)-\mathfrak c
\geq-|m_k-m_{\mathrm{ADM}}(g)|-|c_k-\mathfrak c|.
\end{equation}
\end{proposition}
\begin{proof}
For the area estimate, choose a compact interval $I_A\subset(0,\infty)$ containing $A$ in its interior. The function $\mathcal I_n$ is continuously differentiable on $I_A$, and
\begin{equation}
\label{ch16:equation:detailed-quantitative-I-derivative}
\mathcal I_n'(B)
=\frac{n-2}{2(n-1)\omega_{n-1}}
\left(\frac{B}{\omega_{n-1}}\right)^{-1/(n-1)}
\qquad(B\in I_A).
\end{equation}
Hence, the required Lipschitz constant satisfies
\begin{equation*}
L_A:=\sup_{B\in I_A}|\mathcal I_n'(B)|<\infty.
\end{equation*}
The mean value theorem yields
\begin{equation}
\label{ch16:equation:detailed-quantitative-I-Lipschitz}
\mathcal I_n(A_k)\geq\mathcal I_n(A)-L_A|A_k-A|.
\end{equation}
Theorem \ref{ch16:theorem:penrose-total-area} applied to the regularized exterior implies $m_k\geq\mathcal I_n(A_k)$. On the other hand, we obtain \begin{equation*}
m_k\leq m_{\mathrm{ADM}}(g)+|m_k-m_{\mathrm{ADM}}(g)|.
\end{equation*}
Combining the three inequalities yields
\begin{equation*}
\begin{aligned}
m_{\mathrm{ADM}}(g)+|m_k-m_{\mathrm{ADM}}(g)|
&\geq m_k\\
&\geq\mathcal I_n(A_k)\\
&\geq\mathcal I_n(A)-L_A|A_k-A|.
\end{aligned}
\end{equation*}
Rearranging proves \eqref{ch16:equation:quantitative-area-closure-estimate}.

For the capacity estimate, Bi--Zhu's Proposition 3.6 implies $m_k\geq c_k$. The two numerical errors satisfy
\begin{equation*}
\begin{aligned}
m_{\mathrm{ADM}}(g)+|m_k-m_{\mathrm{ADM}}(g)|
&\geq m_k\\
&\geq c_k
\geq\mathfrak c-|c_k-\mathfrak c|.
\end{aligned}
\end{equation*}
Rearranging proves \eqref{ch16:equation:quantitative-capacity-closure-estimate}. Taking $k\to\infty$ in either estimate establishes the corresponding singular closure inequality.
\end{proof}

\begin{proposition}
\label{ch16:proposition:harmonic-frame-limit}
For the general-exponent regularized family \eqref{ch16:equation:general-multiscale-metric}, assume the uniform harmonic compactness hypothesis of Definition \ref{ch16:defn:uniform-harmonic-compactness}, with $g_{\epsilon,R;\alpha}$ in place of $g_{\epsilon,R}$. Then, after passage to a subsequence, there exists $\beta\in(0,1)$ such that the modified harmonic functions converge in $C^{1,\beta}_{\mathrm{loc}}(M\setminus\mathcal S)$ and weakly in $W^{2,2}_{\mathrm{loc}}(M\setminus\mathcal S)$ to harmonic functions $u_i$ satisfying $u_i(p_0)=0$ and
\begin{equation*}
u_i=x_i+c_i+o(r),
\qquad
\nabla_gu_i=e_i+o(1)
\qquad(r\to\infty)
\end{equation*}
for constants $c_i\in\mathbb R$.
\end{proposition}
\begin{proof}
Fix a compact exhaustion
\begin{equation}
\label{ch16:equation:detailed-harmonic-frame-exhaustion}
\Omega_1\Subset\Omega_2\Subset\cdots
\longrightarrow M\setminus\mathcal S.
\end{equation}
Definition \ref{ch16:defn:uniform-harmonic-compactness} supplies uniform local $H^1$ bounds and uniform coefficients on each $\Omega_m$. Lemma \ref{ch16:lemma:local-compactness-regularized-harmonic} implies parameter-independent $W^{2,p}(\Omega_m)$ bounds for every finite $p$. Choosing $p>n$ and using Morrey embedding yields compactness in $C^{1,\beta_m}(\Omega_m)$ for some $\beta_m>0$.

For a given double sequence, first extract a $C^{1,\beta_1}$-convergent subsequence on $\Omega_1$, then a further subsequence on $\Omega_2$, and continue this process. The diagonal subsequence converges in $C^{1,\beta}_{\mathrm{loc}}(M\setminus\mathcal S)$ for a common smaller $\beta>0$. The uniform $W^{2,2}$ bounds yield weak $W^{2,2}$ convergence on each fixed compact set after another diagonal extraction. Since the coordinate indices $i=1,\dots,n$ form a finite set, one subsequence serves the entire modified harmonic frame.

Harmonicity of every limiting component follows next. Fix $\phi\in C_c^\infty(M\setminus\mathcal S)$ and choose $m$ with $\operatorname{supp}\phi\subset\Omega_m$. At each parameter, the weak harmonic equation is
\begin{equation}
\label{ch16:equation:detailed-harmonic-frame-weak}
\int_{\Omega_m}
\langle\nabla_{g_j}u_{i,j},\nabla_{g_j}\phi\rangle_{g_j}
\,dV_{g_j}=0.
\end{equation}
On $\Omega_m$, the metrics converge locally smoothly away from $\mathcal S$ once the cutoffs have become equal to one there. The functions $u_{i,j}$ converge in $C^1$ and weakly in $W^{2,2}$. Passing to the limit implies \begin{equation}
\label{ch16:equation:detailed-harmonic-frame-limit-weak}
\begin{aligned}
0&=\lim_{j\to\infty}\int_{\Omega_m}
\langle\nabla_{g_j}u_{i,j},\nabla_{g_j}\phi\rangle_{g_j}
\,dV_{g_j}\\
&=\int_{\Omega_m}
\langle\nabla_gu_i,\nabla_g\phi\rangle_g\,dV_g.
\end{aligned}
\end{equation}
Since $\phi$ is arbitrary, the weak limit is distributionally harmonic on $M\setminus\mathcal S$. Elliptic regularity upgrades the weak limit to a smooth harmonic function.

For the end normalization, write $g_j:=g_{\epsilon_j,R_j;\alpha}$. The uniform expansion in Definition \ref{ch16:defn:uniform-harmonic-compactness}(a) implies
\begin{equation}
\label{ch16:equation:detailed-harmonic-frame-end-error}
\begin{aligned}
|u_{i,j}(x)-x_i-c_{i,j}|
&\leq Cr^{1-s+\eta},\\
|\nabla_{g_j}u_{i,j}(x)-e_i|
&\leq Cr^{-s+\eta},\\
|\nabla_{g_j}^2u_{i,j}(x)|
&\leq Cr^{-s-1+\eta}.
\end{aligned}
\end{equation}
On every fixed compact annulus, the metrics and functions converge in $C^1$. The additive constants are bounded, and a further subsequence yields $c_{i,j}\to c_i$. Taking $j\to\infty$ at each fixed $r$ in the first two estimates yields
\begin{equation}
\label{ch16:equation:detailed-harmonic-frame-original-errors}
|u_i-x_i-c_i|\leq Cr^{1-s+\eta},
\qquad
|\nabla_gu_i-e_i|\leq Cr^{-s+\eta}.
\end{equation}
The third estimate in \eqref{ch16:equation:detailed-harmonic-frame-end-error} retains the uniform Hessian bound on the end. Since $1-s+\eta<1$ and $-s+\eta<0$, the two estimates in \eqref{ch16:equation:detailed-harmonic-frame-original-errors} are precisely $u_i=x_i+c_i+o(r)$ and $\nabla_gu_i=e_i+o(1)$.
Pointwise convergence at the fixed basepoint separately yields
\begin{equation}
\label{ch16:equation:detailed-harmonic-frame-basepoint}
u_i(p_0)=\lim_{j\to\infty}u_{i,j}(p_0)=0.
\end{equation}
The limiting frame retains both the original-chart end normalization and the fixed-basepoint normalization.
\end{proof}

\begin{remark}
\label{ch16:remark:nd-condition-minimality}
For \eqref{ch16:equation:singular-penrose-nd}, Theorem \ref{ch16:theorem:series-ii-mass-law} establishes the mass limit in \hyperref[ch16:hyp:mass-area-convergence]{H3} for the double-layer family, while geometric admissibility and area convergence provide the remaining inputs. The original fixed end retains the decay exponent $\tau>(n-2)/2$ from Definition \ref{ch16:defn:singular-asymptotically-flat-general}. In Proposition \ref{ch16:proposition:harmonic-frame-limit}, uniform harmonic compactness identifies the limiting frame. The singular-layer flux and diagonal-error hypotheses control the corresponding errors in the Bochner limits.
\end{remark}

\begin{remark}
\label{ch16:remark:optimal-decay-connected-input}
In dimension three, the regularized geometric input can also be taken from \cite[Theorem 1.1]{ch16:BFM2025}. Assume that each regularized exterior has nonnegative scalar curvature and a connected smooth closed outermost minimal boundary. For each fixed regularization parameter, the Gaussian correction and all of its derivatives decay exponentially on the end. Hence the $C^2$ decay in Definition \ref{ch16:defn:singular-asymptotically-flat-general} yields
\begin{equation*}
|g_j(x)-\delta|+|x|\,|\partial g_j(x)|=O(|x|^{-\tau})
\end{equation*}
in the fixed asymptotic chart, where the implicit constant may depend on $j$. This is precisely the $C^1_\tau$ hypothesis of BFM Theorem 1.1 on the chosen one-ended exterior. The fixed-chart ADM mass is $a_j^2m_{\mathrm{ADM}}(g)$, where $a_j=1-R_j^{-3}$, by \eqref{ch16:equation:series-ii-fixed-mass-law}. Replacing Theorem \ref{ch16:theorem:penrose-total-area} by this input implies
\begin{equation}
\label{ch16:equation:bfm-fixed-chain}
a_j^2m_{\mathrm{ADM}}(g)\geq\sqrt{\frac{A_j}{16\pi}}.
\end{equation}
The same diagonal limit follows with $n=3$ throughout $\tau>1/2$. Thus the connected nonnegative-scalar branch inherits the optimal smooth decay exponent while adding the singular-layer approximation.
\end{remark}

\subsection{Intrinsic Log-Radial Singular Metrics}
\label{ch16:subsection:intrinsic-log-radial}
The approximating metrics for Theorem \ref{ch16:theorem:intrinsic-log-radial-penrose} are constructed in logarithmic radial coordinates. Convolution then commutes with both the radial superharmonic operator and the area-profile operator $q=v'+\kappa_nv$. A separate divergence calibration identifies the outermost minimizing boundary, while a monotone energy establishes the sharp inequality and its equality case directly on the singular metric.

\subsubsection{Conformal geometry and distributional curvature}
\label{ch16:subsubsection:log-radial-geometry}
Logarithmic radial coordinates make the area, mean-curvature, and distributional-curvature identities particularly transparent.

\begin{lemma}
\label{ch16:lemma:log-radial-geometric-identities}
Let $v$ be positive and smooth on an open interval, and put $u(r)=v(\log r)$ and $g=u^{4/(n-2)}g_{\mathrm{euc}}$. Define
\begin{equation}
\label{ch16:equation:log-radial-F-q}
F(r):=r u(r)^{1/\kappa_n},
\qquad
q(t):=v'(t)+\kappa_nv(t).
\end{equation}
Then the sphere $S_r$ has area and outward mean curvature
\begin{equation}
\label{ch16:equation:log-radial-area}
\mathcal A(r):=\mathcal H_g^{n-1}(S_r)
=\omega_{n-1}F(r)^{n-1},
\end{equation}
and
\begin{equation}
\label{ch16:equation:log-radial-mean-curvature}
H_g(r)
=\frac{n-1}{\kappa_n}e^{-t}v(t)^{-n/(n-2)}q(t).
\end{equation}
The scalar curvature is
\begin{equation}
\label{ch16:equation:log-radial-scalar-curvature}
R_g=-\frac{4(n-1)}{n-2}u^{-(n+2)/(n-2)}\Delta u
=-\frac{4(n-1)}{n-2}e^{-2t}v^{-(n+2)/(n-2)}
\left(v''+(n-2)v'\right).
\end{equation}
If $v$ satisfies \eqref{ch16:equation:log-radial-asymptotic}, then
\begin{equation}
\label{ch16:equation:log-radial-mass}
m_{\mathrm{ADM}}(g)=2a.
\end{equation}
\end{lemma}
\begin{proof}
The induced metric on $S_r$ is $(ru^{1/\kappa_n})^2g_{\mathbb S^{n-1}}$, which proves \eqref{ch16:equation:log-radial-area}. Its area-radius is $F$, and its mean curvature is the logarithmic derivative of area with respect to the $g$-unit radial displacement:
\begin{equation}
\label{ch16:equation:log-radial-H-from-area}
H_g=(n-1)u^{-1/\kappa_n}\frac{F'}F.
\end{equation}
Moreover, the chain rule yields
\begin{equation}
\label{ch16:equation:log-radial-F-prime}
\begin{aligned}
r\frac{F'}F
&=1+\frac1{\kappa_n}\frac{v'}v
=\frac{q}{\kappa_nv}.
\end{aligned}
\end{equation}
The mean-curvature formula \eqref{ch16:equation:log-radial-H-from-area} becomes
\begin{equation*}
H_g
=\frac{n-1}{\kappa_n}u^{-1/\kappa_n}\frac{q}{rv}
=\frac{n-1}{\kappa_n}e^{-t}v^{-n/(n-2)}q,
\end{equation*}
which is \eqref{ch16:equation:log-radial-mean-curvature}. The first equality in \eqref{ch16:equation:log-radial-scalar-curvature} is the conformal scalar-curvature formula. For a radial function, we have
\begin{equation*}
\Delta u=u''+\frac{n-1}{r}u'
=e^{-2t}\left(v''+(n-2)v'\right),
\end{equation*}
and the second equality follows.

For the mass flux, the asymptotic expansion yields
\begin{equation*}
u^{2/\kappa_n}
=1+\frac{2a}{\kappa_n}r^{2-n}+O(r^{1-n}),
\qquad
\frac{d}{dr}u^{2/\kappa_n}
=-4ar^{1-n}+O(r^{-n}).
\end{equation*}
Writing $g=h(r)g_{\mathrm{euc}}$ with $h=u^{2/\kappa_n}$, we compute on $S_r$ that
\begin{equation*}
\sum_{i,j}(\partial_jg_{ij}-\partial_ig_{jj})\nu^i
=(1-n)h'
=4(n-1)ar^{1-n}+O(r^{-n}).
\end{equation*}
Consequently, Definition \ref{ch16:defn:adm-mass} yields
\begin{equation*}
\begin{aligned}
m_{\mathrm{ADM}}(g)
&=\admnormalization
\lim_{r\to\infty}\int_{S_r}(1-n)h'\,dA\\
&=\admnormalization\,4(n-1)a\omega_{n-1}
=2a.
\end{aligned}
\end{equation*}
\end{proof}

\begin{lemma}
\label{ch16:lemma:log-radial-strict-area-minimum}
For every log-radially admissible $v$, the rescaled function $z=e^{\kappa_nt}v$ is strictly decreasing before $t_h$ and strictly increasing after $t_h$. Strict monotonicity implies \begin{equation}
\label{ch16:equation:log-radial-strict-area-minimum}
\mathcal A(r)>\mathcal A(r_h)
\qquad(r\neq r_h).
\end{equation}
In particular we conclude that $\Sigma$ is the unique regular minimal coordinate sphere and the strict global area minimizer among all coordinate spheres.
\end{lemma}
\begin{proof}
The derivative is $z'=e^{\kappa_nt}q$. Since $q<0$ before $t_h$ and $q>0$ afterward, the strict monotonicity follows by integration. At a singular time, continuity of $z$ and the one-sided signs preserve the same strict ordering. For $t<t_h$, choose a regular reference $t_0\in(t,t_h)$; the integral of $z'$ over $[t,t_0]$ is negative, and continuity at the remaining singular points implies $z(t)>z(t_0)\geq z(t_h)$. The argument for $t>t_h$ is identical.

To express area through $z$, observe that
\begin{equation}
\label{ch16:equation:detailed-strict-area-z}
z^{(n-1)/\kappa_n}
=e^{(n-1)t}v^{(n-1)/\kappa_n}
=\frac{\mathcal A(e^t)}{\omega_{n-1}}.
\end{equation}
The exponent $(n-1)/\kappa_n$ is positive. Hence the strict ordering of $z$ implies the strict ordering of area. At $t_h$, the identity $q(t_h)=0$ implies $H_g=0$ by \eqref{ch16:equation:log-radial-mean-curvature}. Every other regular coordinate sphere has $q\neq0$ and is nonminimal. 
\end{proof}

\begin{lemma}
\label{ch16:lemma:log-radial-hawking-q}
Let $n=3$ and let $g=v(\log r)^4g_{\mathrm{euc}}$ be a smooth radial conformal metric. With $q=v'+\frac12v$, the Hawking mass of $S_r$ is
\begin{equation}
\label{ch16:equation:log-radial-hawking-q}
m_H(S_r)
=\frac{r v(\log r)^2}{2}
\left(1-4\frac{q(\log r)^2}{v(\log r)^2}\right).
\end{equation}
For the Schwarzschild profile $v(t)=1+a e^{-t}$, equivalently $u(r)=1+a/r$, this expression is identically $2a$.
\end{lemma}
\begin{proof}
For $n=3$ we have $\kappa_3=1/2$. The area and mean-curvature formulas \eqref{ch16:equation:log-radial-area} and \eqref{ch16:equation:log-radial-mean-curvature} become
\begin{equation}
\label{ch16:equation:detailed-hawking-q-area-H}
A(r)=4\pi r^2v^4,
\qquad
H=\frac{4q}{rv^3}.
\end{equation}
Direct integration implies \begin{equation}
\label{ch16:equation:detailed-hawking-q-F}
F(r):=\int_{S_r}H^2\,dA
=\frac{16q^2}{r^2v^6}\,4\pi r^2v^4
=64\pi\frac{q^2}{v^2}.
\end{equation}
The area radius in the Hawking mass is
\begin{equation*}
\sqrt{\frac{A}{16\pi}}=\frac{rv^2}{2}.
\end{equation*}
The Hawking-mass formula \eqref{ch16:equation:hawking-mass-definition} implies
\begin{equation*}
\begin{aligned}
m_H(S_r)
&=\frac{rv^2}{2}
\left(1-\frac{F}{16\pi}\right)\\
&=\frac{rv^2}{2}
\left(1-4\frac{q^2}{v^2}\right),
\end{aligned}
\end{equation*}
which is \eqref{ch16:equation:log-radial-hawking-q}.

For $v(t)=1+a e^{-t}$, equation \eqref{ch16:equation:detailed-isotropic-q} with $n=3$ and $r=e^t$ yields
\begin{equation*}
q=\frac12\left(1-\frac ar\right),
\qquad
\frac{2q}{v}=\frac{r-a}{r+a}.
\end{equation*}
Therefore, the Hawking mass satisfies
\begin{equation}
\label{ch16:equation:detailed-hawking-q-schwarzschild}
\begin{aligned}
m_H(S_r)
&=\frac{rv^2}{2}
\left(1-\left(\frac{r-a}{r+a}\right)^2\right)\\
&=\frac{rv^2}{2}\frac{4ar}{(r+a)^2}
=2a,
\end{aligned}
\end{equation}
where the last step uses $v=(r+a)/r$. This independently verifies that the Hawking mass of every centered Schwarzschild sphere equals the ADM mass $2a$.
\end{proof}

\begin{lemma}
\label{ch16:lemma:log-radial-distributional-curvature}
Let $v$ satisfy parts \textup{(i)} and \textup{(iii)} of Definition \ref{ch16:defn:log-radial-singular-class}. At each $\tau\in\mathcal T$, write
\begin{equation*}
[v'](\tau):=v'(\tau+)-v'(\tau-).
\end{equation*}
Then
\begin{equation}
\label{ch16:equation:log-radial-distributional-decomposition}
-\left(v''+(n-2)v'\right)
=-\left(v''+(n-2)v'\right)_{\mathrm{reg}}
-\sum_{\tau\in\mathcal T}[v'](\tau)\,\delta_\tau
\geq0
\end{equation}
is equivalent to nonnegative regular part together with
\begin{equation}
\label{ch16:equation:log-radial-derivative-jump}
v'(\tau+)\leq v'(\tau-)
\qquad(\tau\in\mathcal T).
\end{equation}
With the normal pointing toward increasing $r$, the mean-curvature jump satisfies
\begin{equation}
\label{ch16:equation:log-radial-mean-curvature-jump}
H_g(\tau+)-H_g(\tau-)
=\frac{n-1}{\kappa_n}e^{-\tau}v(\tau)^{-n/(n-2)}
\left(v'(\tau+)-v'(\tau-)\right)
\leq0.
\end{equation}
Moreover, at the regular time $t_h$, the condition $q(t_h)=0$ is equivalent to $H_g(t_h)=0$.
\end{lemma}
\begin{proof}
Fix a test function $\varphi\in C_c^\infty(\mathbb R)$ and choose $a<b$ such that $\operatorname{supp}\varphi\subset(a,b)$. Enumerate the singular times in this interval by $\tau_1<\cdots<\tau_L$. The definition of the distributional second derivative and integration by parts on each regular interval yield
\begin{equation}
\label{ch16:equation:detailed-distributional-test}
\begin{aligned}
\langle v'',\varphi\rangle
&=\int_a^b v\varphi''\,dt
=-\int_a^b v'\varphi'\,dt\\
&=\sum_{\ell=0}^L\int_{\tau_\ell}^{\tau_{\ell+1}}
v''_{\mathrm{reg}}\varphi\,dt
+\sum_{\ell=1}^L[v'](\tau_\ell)\varphi(\tau_\ell),
\end{aligned}
\end{equation}
where $\tau_0=a$ and $\tau_{L+1}=b$. For the sign computation, start from the distributional identity $\langle v'',\varphi\rangle=-\int_a^bv'\varphi'\,dt$. Integration by parts on each regular interval yields
\begin{equation*}
-\int_{\tau_\ell}^{\tau_{\ell+1}}v'\varphi'\,dt
=\int_{\tau_\ell}^{\tau_{\ell+1}}v''_{\mathrm{reg}}\varphi\,dt
-v'(\tau_{\ell+1}-)\varphi(\tau_{\ell+1})
+v'(\tau_\ell+)\varphi(\tau_\ell).
\end{equation*}
The outer boundary terms vanish because $\varphi(a)=\varphi(b)=0$. At an interior time $\tau_\ell$, the interval on its left contributes $-v'(\tau_\ell-)\varphi(\tau_\ell)$, while the interval on its right contributes $v'(\tau_\ell+)\varphi(\tau_\ell)$. Their sum is $[v'](\tau_\ell)\varphi(\tau_\ell)$, which proves the positive atomic coefficient in \eqref{ch16:equation:detailed-distributional-test}. Adding the first-order term implies
\begin{equation}
\label{ch16:equation:detailed-full-distributional-operator}
\begin{aligned}
&\left\langle-\left(v''+(n-2)v'\right),\varphi\right\rangle\\
&\qquad=-\int_a^b\left(v''+(n-2)v'\right)_{\mathrm{reg}}
\varphi\,dt
-\sum_{\ell=1}^L[v'](\tau_\ell)\varphi(\tau_\ell).
\end{aligned}
\end{equation}
The last display is the weak formulation of \eqref{ch16:equation:log-radial-distributional-decomposition}.

The regular and atomic signs can be tested separately. If $\varphi$ vanishes at every $\tau_\ell$, the atomic terms disappear and nonnegativity of \eqref{ch16:equation:detailed-full-distributional-operator} yields
\begin{equation*}
-\left(v''+(n-2)v'\right)_{\mathrm{reg}}\geq0
\end{equation*}
almost everywhere on each regular interval. For the atomic condition, fix $\tau\in\mathcal T$ and choose a nonnegative $\rho\in C_c^\infty(-1,1)$ with $\int\rho=1$. For $\delta$ smaller than the distance from $\tau$ to every other singular time, define
\begin{equation*}
\varphi_\delta(t):=\rho\left(\frac{t-\tau}{\delta}\right).
\end{equation*}
Its amplitude contains no factor $\delta^{-1}$. Applied to \eqref{ch16:equation:detailed-full-distributional-operator}, this test function yields
\begin{equation*}
\begin{aligned}
0&\leq
-\int_{\tau-\delta}^{\tau+\delta}
\left(v''+(n-2)v'\right)_{\mathrm{reg}}\varphi_\delta\,dt
-[v'](\tau)\\
&\leq
\sup_{[-1,1]}\rho\,
\int_{\tau-\delta}^{\tau+\delta}
\left|\left(v''+(n-2)v'\right)_{\mathrm{reg}}\right|dt
-[v'](\tau).
\end{aligned}
\end{equation*}
The integral tends to zero as $\delta\to0$ because the regular part is locally integrable. Hence $-[v'](\tau)\geq0$, which is \eqref{ch16:equation:log-radial-derivative-jump}. Conversely, nonpositive derivative jumps and a nonnegative regular part make the right side of \eqref{ch16:equation:detailed-full-distributional-operator} nonnegative for every nonnegative test function.

For the geometric interpretation, write $C(\tau)$ for the positive factor
\begin{equation*}
C(\tau):=\frac{n-1}{\kappa_n}e^{-\tau}v(\tau)^{-n/(n-2)}.
\end{equation*}
Formula \eqref{ch16:equation:log-radial-mean-curvature} establishes the two one-sided identities
\begin{equation*}
H_g(\tau\pm)=C(\tau)q(\tau\pm).
\end{equation*}
Continuity of $v$ implies that $C$ has the same value on both sides. Since $q=v'+\kappa_nv$, subtraction yields
\begin{equation*}
\begin{aligned}
H_g(\tau+)-H_g(\tau-)
&=C(\tau)\bigl(q(\tau+)-q(\tau-)\bigr)\\
&=C(\tau)\bigl(v'(\tau+)-v'(\tau-)\bigr),
\end{aligned}
\end{equation*}
which is \eqref{ch16:equation:log-radial-mean-curvature-jump}. The inequality is the pointwise mean-curvature form of the positive atomic measure. Finally, the time $t_h$ is regular, and no atomic term is present there. The positive factor $C(t_h)$ makes $q(t_h)=0$ equivalent to $H_g(t_h)=0$.
\end{proof}

\begin{lemma}
\label{ch16:lemma:canonical-reduced-boundary-calibration}
Let $E$ be a Caccioppoli exterior in the extended smooth manifold and let $E^{op}$ be its canonical open representative in the convention of \cite[Definition 2.1]{ch16:BiZhu2026}. Replacing $E$ by $E^{op}$ leaves the reduced boundary and every perimeter used in the minimizing-enclosure argument unchanged. If $\partial E$ is smooth and compact, then the measure-theoretic boundary, the topological boundary, and the reduced boundary agree, and their $\mathcal H_g^{n-1}$-measure equals the perimeter of $E$.
\end{lemma}
\begin{proof}
The definition of the reduced boundary depends only on the measure equivalence class of $E$. Canonical representatives differ from the original set by a null set; for every finite-perimeter competitor $F$ used in the definition we have
\begin{equation}
\label{ch16:equation:detailed-canonical-perimeter-invariance}
P(E)=P(E^{op}),
\qquad
\partial^*E=\partial^*E^{op}.
\end{equation}
The invariance of the symmetric differences follows from the same null-set identity. Consequently, the minimizing-enclosure inequalities are unaffected by the replacement.

Suppose now that $\Sigma=\partial E$ is smooth and compact. At every $x\in\Sigma$, a boundary chart maps $E$ locally to a half-space. The change of variables is Lipschitz in that chart, and the Euclidean half-space densities are
\begin{equation}
\label{ch16:equation:detailed-canonical-half-space-density}
\lim_{r\to0}\frac{|B_r(x)\cap E|}{|B_r(x)|}=\frac12.
\end{equation}
Thus $x$ belongs to the measure-theoretic boundary. The same chart yields density one in $\operatorname{int}E$ and density zero in the exterior of its closure; no other point belongs to that boundary. The measure-theoretic boundary equals $\Sigma$.

In a smooth boundary chart, the reduced boundary is also the entire topological boundary because the measure-theoretic unit normal exists at every point. For a continuous metric, the chart Jacobian is continuous and tends to its value at $x$ as $r\to0$. Hence the metric reduced-boundary measure agrees with the perimeter measure induced by $g$. For the log-radial exteriors used below, all boundaries are smooth spheres; every occurrence of $\mathcal H_g^{n-1}(\Sigma)$ in the calibration can equivalently be read as the perimeter $P_g(E)$. The same identification applies to competitors after passing to their canonical representatives.
\end{proof}

\subsubsection{Almost-minimizing smooth boundaries}
\label{ch16:subsubsection:smooth-almost-minimizing}

The following local calibration fact applies to the smooth boundaries produced below. We use the almost-minimizing convention of \cite[Definition 2.1]{ch16:BiZhu2026}.

\begin{lemma}
\label{ch16:lemma:smooth-boundary-almost-minimizing}
Let $(E,g)$ be an exterior whose compact boundary $\Sigma=\partial E$ is smooth and admits a $C^2$ extension of the metric across $\Sigma$. Then there exist $\beta\geq0$ and $r_0>0$ such that $\Sigma$ is $(\beta,1,r_0,g)$-almost-minimizing.
\end{lemma}
\begin{proof}
After taking canonical open representatives, choose a tubular neighborhood $U$ of $\Sigma$ in the extended manifold. The geodesic normal field supplies a smooth vector field $X$ with the following properties on a smaller tubular neighborhood:
\begin{equation*}
|X|_g\leq1,
\qquad
X|_\Sigma=\nu_E,
\qquad
|\operatorname{div}_gX|\leq C_0,
\end{equation*}
where $\nu_E$ is the outward unit normal of $E$. The tubular radius is fixed by the compact geometry of $\Sigma$ and its $C^2$ metric extension.

Let $F$ be an exterior Caccioppoli set with $E\triangle F\subset B_g(x,r)$. The sets $E$ and $F$ coincide away from this ball. If the ball is disjoint from $\Sigma$, then $\partial^*F$ differs from $\Sigma$ only by an additional boundary inside the ball, and its perimeter is at least that of $\Sigma$. We assume that the ball meets $\Sigma$. Choose $r_1$ small enough that every such ball with $r\leq r_1$ lies in $U$.

Define the two regions
\begin{equation}
\label{ch16:equation:detailed-two-sided-variation}
D_+:=F\setminus E,
\qquad
D_-:=E\setminus F.
\end{equation}
Both have finite perimeter and are contained in $U$. On $D_+$, the original boundary portion of $\Sigma$ has normal $-\nu_E$ when regarded as part of $\partial^*D_+$. On $D_-$, it has normal $\nu_E$. Applying the Gauss--Green formula on each region and using $X|_\Sigma=\nu_E$ imply the two inequalities
\begin{equation}
\label{ch16:equation:detailed-plus-calibration}
\mathcal H_g^{n-1}(\Sigma\cap\partial^*D_+)
\leq
\mathcal H_g^{n-1}(\partial^*D_+\setminus\Sigma)
+\int_{D_+}|\operatorname{div}_gX|\,dV_g
\end{equation}
and
\begin{equation}
\label{ch16:equation:detailed-minus-calibration}
\mathcal H_g^{n-1}(\Sigma\cap\partial^*D_-)
\leq
\mathcal H_g^{n-1}(\partial^*D_-\setminus\Sigma)
+\int_{D_-}|\operatorname{div}_gX|\,dV_g.
\end{equation}
Consider the flat local model in which $E$ is a half-space and $X$ is its constant outward normal. If $F$ adds an outward bump, the flux on the curved cap is strictly smaller than its area, while the flux on the original flat disk equals its area. The divergence identity implies precisely the area gain of the bump. An inward bump reverses the two regions and has the same conclusion. The bounded divergence accounts for the curvature of the actual tubular field.

The two essential interface portions $\Sigma\cap\partial^*D_\pm$ cover the part of $\Sigma$ affected by the variation, up to an $\mathcal H^{n-1}$-null set. We use these measure-theoretic interfaces rather than the topological closures of $D_\pm$; the common exterior part cancels when global perimeters are compared. Adding \eqref{ch16:equation:detailed-plus-calibration} and \eqref{ch16:equation:detailed-minus-calibration} implies
\begin{equation}
\label{ch16:equation:smooth-boundary-calibration}
\begin{aligned}
&\mathcal H_g^{n-1}(\Sigma)-\mathcal H_g^{n-1}(\partial F)\\
&\qquad\leq
\sum_{\sigma\in\{+,-\}}
\left(\int_{D_\sigma}|\operatorname{div}_gX|\,dV_g\right)\\
&\qquad\leq C_0|E\triangle F|_g.
\end{aligned}
\end{equation}
The new boundary fluxes are estimated by perimeter using $|X|_g\leq1$, and the common reduced boundary outside $B_g(x,r)$ cancels. Combining the outward and inward variations establishes the estimate \eqref{ch16:equation:smooth-boundary-calibration}.

It remains to convert volume into the almost-minimizing scale. The $C^2$ metric extension and compactness produce a constant $C_1$ such that
\begin{equation*}
|B_g(x,r)|_g\leq C_1r^n
\qquad(0<r\leq r_1).
\end{equation*}
The volume bound implies \begin{equation*}
\mathcal H_g^{n-1}(\Sigma)-\mathcal H_g^{n-1}(\partial F)
\leq C_0C_1r^n.
\end{equation*}
Choose $r_0\in(0,r_1]$ and define $\beta:=C_0C_1$. For every $r\leq r_0$ we then have the explicit identity
\begin{equation*}
C_0C_1r^n=\beta r^{n-1+1}.
\end{equation*}
Thus, the area satisfies
\begin{equation*}
\mathcal H_g^{n-1}(\Sigma)
\leq\mathcal H_g^{n-1}(\partial F)+\beta r^{n-1+1}.
\end{equation*}
The canonical-representative convention identifies the measure-theoretic and topological boundaries in \cite[Definition 2.1]{ch16:BiZhu2026}; this is the required $(\beta,1,r_0,g)$-almost-minimizing property.
\end{proof}

\subsubsection{Log-radial mollification and convergence of horizons}
\label{ch16:subsubsection:log-radial-mollification}

Fix once and for all a nonnegative $\eta\in C_c^\infty(\mathbb R)$ with $\operatorname{supp}\eta\subset[-1,1]$ and $\int_{\mathbb R}\eta=1$. Set
\begin{equation}
\label{ch16:equation:log-radial-mollifier}
\eta_k(s):=k\eta(ks),
\qquad
v_k:=\eta_k*v.
\end{equation}

\begin{lemma}
\label{ch16:lemma:log-radial-smoothing}
Let $v$ satisfy parts \textup{(i)}--\textup{(iv)} of Definition \ref{ch16:defn:log-radial-singular-class}. Then every $v_k$ is smooth and positive, satisfies the distributional superharmonic inequality, and obeys
\begin{equation}
\label{ch16:equation:log-radial-smoothed-asymptotic}
v_k^{(j)}(t)
=\frac{d^j}{dt^j}\left(1+a\mu_k e^{-(n-2)t}\right)
+O\!\left(e^{-(n-1)t}\right),
\qquad j=0,1,2,
\end{equation}
where
\begin{equation}
\label{ch16:equation:log-radial-mass-moment}
\mu_k:=\int_{\mathbb R}\eta_k(s)e^{(n-2)s}\,ds
=\int_{\mathbb R}\eta(y)e^{(n-2)y/k}\,dy
\longrightarrow1.
\end{equation}
For every sufficiently large $k$, the smooth function
\begin{equation}
\label{ch16:equation:log-radial-smoothed-q}
q_k:=v_k'+\kappa_nv_k=\eta_k*q
\end{equation}
has a nonempty compact zero set, all of whose elements lie in $(t_h-k^{-1},t_h+k^{-1})$. If $t_k$ denotes its largest zero, then
\begin{equation}
\label{ch16:equation:log-radial-smoothed-sign}
t_k\longrightarrow t_h,
\qquad
q_k(t_k)=0,
\qquad
q_k(t)>0\quad\text{for every }t>t_k.
\end{equation}
Furthermore, with $u_k(r)=v_k(\log r)$ and $g_k=u_k^{4/(n-2)}g_{\mathrm{euc}}$, the sphere $\Sigma_k:=\{r=e^{t_k}\}$ satisfies
\begin{equation}
\label{ch16:equation:log-radial-smoothed-mass-area}
m_{\mathrm{ADM}}(g_k)=2a\mu_k\longrightarrow2a,
\qquad
\mathcal H_{g_k}^{n-1}(\Sigma_k)\longrightarrow
\mathcal H_g^{n-1}(\Sigma).
\end{equation}
\end{lemma}
\begin{proof}
Positivity of $v_k$ follows from positivity of $v$ and $\eta_k$. Smoothness and the identities $v_k'= \eta_k*v'$ and $v_k''=\eta_k*v''$ hold distributionally. Since convolution has constant coefficients, we obtain
\begin{equation*}
-\left(v_k''+(n-2)v_k'\right)
=\eta_k*\left[-\left(v''+(n-2)v'\right)\right]\geq0
\end{equation*}
and $q_k=\eta_k*q$. The expansion \eqref{ch16:equation:log-radial-smoothed-asymptotic} follows by convolving each term in \eqref{ch16:equation:log-radial-asymptotic}. Indeed, convolution of $e^{-(n-2)t}$ produces the factor $\mu_k$, and convolution of the remainder produces the additional bounded moment
\begin{equation*}
\int_{\mathbb R}\eta_k(s)e^{(n-1)s}\,ds
=\int_{\mathbb R}\eta(y)e^{(n-1)y/k}\,dy.
\end{equation*}
Dominated convergence proves $\mu_k\to1$.

The sign of $q$ alone locates the zeros. Since $\operatorname{supp}\eta_k\subset[-k^{-1},k^{-1}]$, the convolution averages values strictly before $t_h$ when $t\leq t_h-k^{-1}$, and values strictly after $t_h$ when $t\geq t_h+k^{-1}$. These observations yield
\begin{equation}
\label{ch16:equation:log-radial-two-sided-bracket}
q_k(t)<0\quad(t\leq t_h-k^{-1}),
\qquad
q_k(t)>0\quad(t\geq t_h+k^{-1}).
\end{equation}
The intermediate value theorem produces a zero in $(t_h-k^{-1},t_h+k^{-1})$, and every zero belongs to this interval. The zero set is compact. We let $t_k$ be its largest element.

The definition of $t_k$ implies $q_k(t_k)=0$ and $|t_k-t_h|<k^{-1}$. If $q_k$ were nonpositive at some $t_0\in(t_k,t_h+k^{-1})$, then the second inequality in \eqref{ch16:equation:log-radial-two-sided-bracket} and the intermediate value theorem would produce another zero in $[t_0,t_h+k^{-1}]$, contrary to the outermost choice. Together with the same inequality at times beyond $t_h+k^{-1}$, this proves
\begin{equation*}
q_k(t)>0
\qquad(t>t_k).
\end{equation*}
In particular we have $t_k\to t_h$.

The mass formula follows from \eqref{ch16:equation:log-radial-mass} applied to the expansion \eqref{ch16:equation:log-radial-smoothed-asymptotic}. For the area we use \eqref{ch16:equation:log-radial-area} to obtain
\begin{equation}
\label{ch16:equation:log-radial-explicit-area}
A_k=\omega_{n-1}e^{(n-1)t_k}v_k(t_k)^{(n-1)/\kappa_n}.
\end{equation}
Local uniform convergence $v_k\to v$ on $[t_h-1,t_h+1]$, continuity of $v$, and $t_k\to t_h$ yield
\begin{equation*}
|v_k(t_k)-v(t_h)|
\leq\sup_{[t_h-1,t_h+1]}|v_k-v|+|v(t_k)-v(t_h)|
\longrightarrow0.
\end{equation*}
This convergence and \eqref{ch16:equation:log-radial-explicit-area} imply $A_k\to A$, where
\begin{equation}
\label{ch16:equation:log-radial-target-area}
A=\omega_{n-1}e^{(n-1)t_h}v(t_h)^{(n-1)/\kappa_n}.
\end{equation}
\end{proof}

\subsubsection{Convergence of metrics and curvature measures}
\label{ch16:subsubsection:log-radial-measure-convergence}
Mollification yields local metric convergence together with weak convergence of the nonnegative curvature measures.

\begin{lemma}
\label{ch16:lemma:log-radial-measure-convergence}
Under the hypotheses of Lemma \ref{ch16:lemma:log-radial-smoothing}, the mollified functions satisfy $v_k\to v$ locally uniformly and $v_k\to v$ smoothly on every compact subset of $\mathbb R\setminus\mathcal T$. The associated metrics converge locally uniformly. Moreover, the nonnegative curvature measures
\begin{equation}
\label{ch16:equation:log-radial-curvature-measures}
\mu:=-\left(v''+(n-2)v'\right),
\qquad
\mu_k:=-\left(v_k''+(n-2)v_k'\right)
\end{equation}
converge weakly to $\mu$ on compact subsets, in the sense that
\begin{equation}
\label{ch16:equation:log-radial-measure-weak-limit}
\int_{\mathbb R}\varphi\,d\mu_k
\longrightarrow\int_{\mathbb R}\varphi\,d\mu
\qquad
\left(\varphi\in C_c(\mathbb R)\right).
\end{equation}
\end{lemma}
\begin{proof}
Continuity of $v$ and compact support of $\eta_k$ imply local uniform convergence. More precisely, if $K$ is compact and $\omega_K$ is a modulus of continuity of $v$ on a fixed compact neighborhood of $K$, then
\begin{equation}
\label{ch16:equation:detailed-measure-uniform-v}
\begin{aligned}
|v_k(t)-v(t)|
&\leq\int_{\mathbb R}\eta_k(s)|v(t-s)-v(t)|\,ds\\
&\leq\omega_K(k^{-1})\longrightarrow0
\qquad(t\in K).
\end{aligned}
\end{equation}
On a compact interval disjoint from $\mathcal T$, all derivatives of $v$ are continuous, and the same estimate applied to $v^{(j)}$ proves local smooth convergence there.

Since $v$ is locally uniformly bounded away from zero and infinity, continuity of $v\mapsto v^{4/(n-2)}$ produces a locally uniform metric estimate. Indeed, on a fixed compact set $K$ we have
\begin{equation}
\label{ch16:equation:detailed-measure-metric-uniform}
\begin{aligned}
&|u_k^{4/(n-2)}-u^{4/(n-2)}|\\
&\qquad\leq C_K|u_k-u|
=C_K|v_k-v|\longrightarrow0.
\end{aligned}
\end{equation}
Thus $g_k\to g$ locally uniformly.

For the measure statement, let $\eta_k^-(s):=\eta_k(-s)$. The convolution definition of a distribution yields
\begin{equation}
\label{ch16:equation:detailed-measure-convolution-duality}
\int_{\mathbb R}\varphi\,d\mu_k
=\left\langle\mu,\eta_k^-*\varphi\right\rangle.
\end{equation}
If $\operatorname{supp}\varphi\subset[-L,L]$, then $\eta_k^-*\varphi$ is supported in the fixed interval $[-L-1,L+1]$. Furthermore, we obtain \begin{equation}
\label{ch16:equation:detailed-measure-test-convergence}
\left|\eta_k^-*\varphi-\varphi\right|
\leq\int_{\mathbb R}\eta_k(s)|\varphi(t+s)-\varphi(t)|\,ds
\longrightarrow0
\end{equation}
uniformly in $t$, because $\varphi$ is uniformly continuous. Since $\mu$ is a nonnegative locally finite Radon measure by \eqref{ch16:equation:log-radial-superharmonic}, convergence in the support--uniform topology yields
\begin{equation*}
\left\langle\mu,\eta_k^-*\varphi\right\rangle
\longrightarrow\left\langle\mu,\varphi\right\rangle
=\int_{\mathbb R}\varphi\,d\mu.
\end{equation*}
Passing to the limit implies \eqref{ch16:equation:log-radial-measure-weak-limit}. In particular, if $\varphi$ equals one near a singular time $\tau$ and vanishes near every other point of $\mathcal T$, the limit isolates the atomic coefficient $-[v'](\tau)$. Thus the positive surface measures converge together with the absolutely continuous part.
\end{proof}

\subsubsection{Explicit capacitary potentials and capacity convergence}
\label{ch16:subsubsection:log-radial-capacity}
Spherical symmetry reduces the capacitary potential to an explicit integral and makes its limit directly computable.

\begin{lemma}
\label{ch16:lemma:log-radial-capacity}
Let $v$ be log-radially admissible, and let $(E_k,g_k)$ be the smooth exteriors constructed in Lemma \ref{ch16:lemma:log-radial-smoothing}. Their capacitary potentials and normalized capacities are
\begin{equation}
\label{ch16:equation:log-radial-capacity-potential}
w_k(r)=C_k\int_r^\infty \rho^{1-n}u_k(\rho)^{-2}\,d\rho,
\qquad
C_k:=\left(\int_{r_k}^\infty \rho^{1-n}u_k(\rho)^{-2}\,d\rho\right)^{-1},
\end{equation}
where $r_k=e^{t_k}$, and
\begin{equation}
\label{ch16:equation:log-radial-capacity-value}
c(\Sigma_k,g_k)=\frac{C_k}{n-2}.
\end{equation}
Consequently, there is a number $\mathfrak c$ such that
\begin{equation}
\label{ch16:equation:log-radial-capacity-limit}
c(\Sigma_k,g_k)\longrightarrow\mathfrak c
:=\frac1{n-2}\left(\int_{r_h}^\infty
\rho^{1-n}u(\rho)^{-2}\,d\rho\right)^{-1}.
\end{equation}
Thus the log-radial family satisfies the capacity limit in \hyperref[ch16:hyp:capacity-convergence]{H4}.
\end{lemma}
\begin{proof}
For a conformal metric $g_k=u_k^{4/(n-2)}g_{\mathrm{euc}}$, the conformal Laplacian of a radial function is computed from $g_k^{ij}=u_k^{-4/(n-2)}\delta^{ij}$ and $\sqrt{\det g_k}=u_k^{2n/(n-2)}$. The divergence formula yields
\begin{equation}
\label{ch16:equation:detailed-capacity-conformal-laplacian}
\Delta_{g_k}w
=u_k^{-4/(n-2)}\left(\Delta w
+2u_k^{-1}\langle\nabla u_k,\nabla w\rangle\right).
\end{equation}
For radial $w_k$, this becomes
\begin{equation}
\label{ch16:equation:detailed-capacity-radial-laplacian}
\Delta_{g_k}w_k
=u_k^{-4/(n-2)}\left(w_k''+\frac{n-1}{r}w_k'
+2\frac{u_k'}u_k w_k'\right).
\end{equation}
The integrating factor is $r^{n-1}u_k^2$, since
\begin{equation*}
\frac{d}{dr}\log\left(r^{n-1}u_k^2\right)
=\frac{n-1}{r}+2\frac{u_k'}{u_k}.
\end{equation*}
Therefore the harmonic equation is equivalent to
\begin{equation}
\label{ch16:equation:detailed-capacity-integrated-ode}
\frac{d}{dr}\left(r^{n-1}u_k^2w_k'\right)=0.
\end{equation}
After choosing the sign so that $w_k$ decreases, its solution is
\begin{equation}
\label{ch16:equation:detailed-capacity-w-prime}
w_k'(r)=-C_k r^{1-n}u_k(r)^{-2}.
\end{equation}
Integrating from $r$ to infinity and using $w_k(\infty)=0$ implies \eqref{ch16:equation:log-radial-capacity-potential}. The value of $C_k$ is fixed by $w_k(r_k)=1$. The integrand is asymptotic to $\rho^{1-n}$; the integral converges and
\begin{equation}
\label{ch16:equation:detailed-capacity-asymptotic}
w_k(r)=\frac{C_k}{n-2}r^{2-n}+O(r^{1-n})
\qquad(r\to\infty).
\end{equation}

For the normalized capacity, let $s_k$ be $g_k$-arclength in the radial direction. Then $ds_k=u_k^{2/(n-2)}dr$, and \eqref{ch16:equation:detailed-capacity-w-prime} yields
\begin{equation}
\label{ch16:equation:detailed-capacity-normal-derivative}
\frac{dw_k}{ds_k}
=-C_k r^{1-n}u_k^{-2(n-1)/(n-2)}.
\end{equation}
The induced area element on $S_r$ is
\begin{equation*}
dA_{g_k}=u_k^{2(n-1)/(n-2)}r^{n-1}\,d\Omega_{n-1}.
\end{equation*}
The conformal powers cancel exactly in the boundary flux. Since $w_k$ is harmonic, integration by parts over $\{r_k<r<R\}$ yields
\begin{equation}
\label{ch16:equation:detailed-capacity-flux-computation}
\begin{aligned}
\int_{E_k}|\nabla_{g_k}w_k|_{g_k}^2\,dV_{g_k}
&=\lim_{R\to\infty}\int_{r_k<r<R}
\Delta_{g_k}\left(\frac{w_k^2}{2}\right)dV_{g_k}\\
&=C_k\omega_{n-1}.
\end{aligned}
\end{equation}
The outer flux vanishes because \eqref{ch16:equation:detailed-capacity-asymptotic} and its differentiated form imply $|w_k\partial_\nu w_k|=O(R^{3-2n})$. Multiplication by the area $O(R^{n-1})$ produces the order $O(R^{2-n})$, which tends to zero for $n\geq3$. The inner flux equals $C_k\omega_{n-1}$ because $w_k=1$ there and the normal points into the interior of the level-set region. Finally, we have $n(n-2)\omega_n=(n-2)\omega_{n-1}$; Definition \ref{ch16:defn:regularized-capacity} yields
\begin{equation*}
c(\Sigma_k,g_k)
=\frac{C_k\omega_{n-1}}{n(n-2)\omega_n}
=\frac{C_k}{n-2}.
\end{equation*}
The capacity formula \eqref{ch16:equation:log-radial-capacity-value} follows.

To pass to the limit, choose a fixed regular $r_0\in(r_-,r_h)$. Split the integral defining $C_k^{-1}$ into
\begin{equation}
\label{ch16:equation:detailed-capacity-integral-split}
\int_{r_k}^{r_0}\rho^{1-n}u_k^{-2}\,d\rho
+\int_{r_0}^\infty\rho^{1-n}u_k^{-2}\,d\rho.
\end{equation}
For all sufficiently large $k$ we have $r_k>r_0$. Local uniform convergence and uniform positivity on $[r_0,r_h+1]$ give
\begin{equation*}
\int_{r_k}^{r_0}\rho^{1-n}u_k^{-2}\,d\rho
\longrightarrow
\int_{r_h}^{r_0}\rho^{1-n}u^{-2}\,d\rho.
\end{equation*}
For the second integral, local uniform convergence together with the uniform end expansion supplies constants $c_1,c_2>0$ such that $c_1\leq u_k\leq c_2$ on $[r_0,\infty)$ for all sufficiently large $k$. Hence the integrands are dominated by $c_1^{-2}\rho^{1-n}$, which is integrable. Pointwise convergence and dominated convergence therefore give
\begin{equation*}
\int_{r_0}^{\infty}\rho^{1-n}u_k^{-2}\,d\rho
\longrightarrow
\int_{r_0}^{\infty}\rho^{1-n}u^{-2}\,d\rho.
\end{equation*}
Adding the two limits yields
\begin{equation*}
C_k^{-1}\longrightarrow
\int_{r_h}^\infty\rho^{1-n}u^{-2}\,d\rho.
\end{equation*}
Taking reciprocals and dividing by $n-2$ proves \eqref{ch16:equation:log-radial-capacity-limit}. Together with the mass convergence in Lemma \ref{ch16:lemma:log-radial-smoothing}, this implies \hyperref[ch16:hyp:capacity-convergence]{H4}.
\end{proof}

\begin{remark}
\label{ch16:remark:log-radial-capacity-schwarzschild}
For the three-dimensional Schwarzschild profile $u=1+a/r$, the horizon is $r_h=a$. The integral in \eqref{ch16:equation:log-radial-capacity-limit} is
\begin{equation*}
\int_a^\infty r^{-2}\left(1+\frac ar\right)^{-2}dr
=\int_a^\infty(r+a)^{-2}dr
=\frac1{2a}.
\end{equation*}
Thus $\mathfrak c=2a=m_{\mathrm{ADM}}$, in agreement with equality in the mass--capacity inequality. The explicit potentials in \eqref{ch16:equation:log-radial-capacity-potential} provide a second, capacity-based realization of the singular limit in addition to the area realization.
\end{remark}

\begin{example}
\label{ch16:example:explicit-schwarzschild-capacitary-potential}
In dimension three and with $u=1+a/r$, the explicit capacitary potential from \eqref{ch16:equation:log-radial-capacity-potential} is
\begin{equation}
\label{ch16:equation:explicit-schwarzschild-capacitary-potential}
w(r)=\frac{2a}{r+a}.
\end{equation}
Indeed, the conformal factor satisfies $u^2=(r+a)^2/r^2$, and hence
\begin{equation*}
w'(r)=-\frac{2a}{(r+a)^2}
=-2a r^{-2}u(r)^{-2},
\end{equation*}
which is exactly \eqref{ch16:equation:detailed-capacity-w-prime} with $C=2a$. At the horizon $r=a$, we have $w(a)=1$, while $w(r)\to0$ at infinity. The integrated harmonic equation \eqref{ch16:equation:detailed-capacity-integrated-ode} holds.

The unit normal derivative at the horizon is
\begin{equation*}
\left.\frac{dw}{ds}\right|_{r=a}
=u(a)^{-2}w'(a)
=\frac14\left(-\frac1{2a}\right)
=-\frac1{8a}.
\end{equation*}
The horizon area is $64\pi a^2$. Therefore the Dirichlet energy, computed by the boundary flux in \eqref{ch16:equation:detailed-capacity-flux-computation}, is
\begin{equation*}
\int_E|\nabla_gw|_g^2\,dV_g
=\frac1{8a}\cdot64\pi a^2
=8\pi a.
\end{equation*}
The normalization $4\pi$ in dimension three yields
\begin{equation*}
c(\Sigma,g)=\frac{8\pi a}{4\pi}=2a=m_{\mathrm{ADM}}(g),
\end{equation*}
which is a direct verification of \eqref{ch16:equation:log-radial-capacity-value} and the mass--capacity equality in the model case.
\end{example}

\begin{proposition}
\label{ch16:proposition:schwarzschild-capacity-all-dimensions}
For the arbitrary-dimensional profile in Lemma \ref{ch16:lemma:detailed-isotropic-schwarzschild}, the normalized capacity of the horizon is
\begin{equation}
\label{ch16:equation:schwarzschild-capacity-all-dimensions}
\mathfrak c=2a=m_{\mathrm{ADM}}(g_a).
\end{equation}
\end{proposition}
\begin{proof}
By \eqref{ch16:equation:log-radial-capacity-limit}, it suffices to evaluate
\begin{equation}
\label{ch16:equation:detailed-schwarzschild-capacity-integral}
I_a:=\int_{r_h}^\infty \rho^{1-n}
\left(1+a\rho^{2-n}\right)^{-2}d\rho.
\end{equation}
Use the substitution
\begin{equation}
\label{ch16:equation:detailed-schwarzschild-capacity-substitution}
y:=a\rho^{2-n},
\qquad
\rho=(a/y)^{1/(n-2)}.
\end{equation}
Then $y=1$ at $\rho=r_h$ and $y\to0$ as $\rho\to\infty$, and
\begin{equation*}
d\rho=-\frac1{n-2}a^{1/(n-2)}
y^{-1/(n-2)-1}dy.
\end{equation*}
The radial factor is $\rho^{1-n}=(a/y)^{(1-n)/(n-2)}$. Multiplying the two factors yields
\begin{equation}
\label{ch16:equation:detailed-schwarzschild-capacity-jacobian}
\rho^{1-n}d\rho
=-\frac1{(n-2)a}\,dy,
\end{equation}
because the exponent of $y$ is
\begin{equation*}
\frac{n-1}{n-2}-\frac1{n-2}-1=0.
\end{equation*}
The change of variables implies \begin{equation}
\label{ch16:equation:detailed-schwarzschild-capacity-final-integral}
\begin{aligned}
I_a
&=\frac1{(n-2)a}\int_0^1(1+y)^{-2}dy\\
&=\frac1{(n-2)a}\left[-(1+y)^{-1}\right]_{y=0}^{1}
=\frac1{2(n-2)a}.
\end{aligned}
\end{equation}
Taking the reciprocal in \eqref{ch16:equation:log-radial-capacity-limit} yields
\begin{equation*}
\mathfrak c=\frac1{n-2}I_a^{-1}=2a.
\end{equation*}
The mass identity in Lemma \ref{ch16:lemma:detailed-isotropic-schwarzschild} implies the arbitrary-dimensional Schwarzschild normalization of the explicit capacity formula.
\end{proof}

\subsubsection{Quantitative convergence at a nondegenerate horizon}
\label{ch16:subsubsection:log-radial-quantitative-rates}
Nondegeneracy upgrades qualitative horizon stability to explicit estimates for position, area, and mass.

\begin{lemma}
\label{ch16:lemma:log-radial-general-horizon-stability}
Let $v$ be $C^2$ near $t_h$, with $q(t_h)=0$ and $q'(t_h)>0$. Suppose that each $v_\delta$ is $C^2$ on a fixed neighborhood $I_0$ of $t_h$, that $v_\delta\to v$ in $C^1(I_0)$, and that
\begin{equation}
\label{ch16:equation:general-horizon-derivative-barrier}
q_\delta'(t)\geq\frac{q'(t_h)}2
\qquad(t\in I_0)
\end{equation}
for every sufficiently small $\delta$. Then, for every sufficiently small $\delta$, the function $q_\delta$ has a unique zero $t_\delta$ in $I_0$, and
\begin{equation}
\label{ch16:equation:general-horizon-stability-rate}
|t_\delta-t_h|
\leq\frac{2}{q'(t_h)}
\|q_\delta-q\|_{C^0(I_0)}.
\end{equation}
Furthermore, the areas of $\Sigma_\delta:=\{r=e^{t_\delta}\}$ satisfy
\begin{equation}
\label{ch16:equation:general-horizon-area-stability}
|A_\delta-A|
\leq C\left(|t_\delta-t_h|
+\|v_\delta-v\|_{C^0(I_0)}\right)
\end{equation}
with $C$ depending only on the fixed local geometry.
\end{lemma}
\begin{proof}
Set $c_0:=q'(t_h)$ and
\begin{equation}
\label{ch16:equation:detailed-general-horizon-epsilon}
\varepsilon_\delta:=\|q_\delta-q\|_{C^0(I_0)}.
\end{equation}
Since $q(t_h)=0$ we have $|q_\delta(t_h)|\leq\varepsilon_\delta$. For $t>t_h$ in $I_0$, the derivative barrier and the mean value theorem yield
\begin{equation}
\label{ch16:equation:detailed-general-horizon-right-sign}
\begin{aligned}
q_\delta(t)
&=q_\delta(t_h)+\int_{t_h}^t q_\delta'(\tau)\,d\tau\\
&\geq-\varepsilon_\delta+\frac{c_0}{2}(t-t_h).
\end{aligned}
\end{equation}
For $t<t_h$, the same computation with reversed orientation yields
\begin{equation}
\label{ch16:equation:detailed-general-horizon-left-sign}
q_\delta(t)
\leq\varepsilon_\delta-\frac{c_0}{2}(t_h-t).
\end{equation}
Since $\varepsilon_\delta\to0$, after further shrinking $\delta$ we may assume that the interval
\begin{equation*}
I_\delta:=\left[t_h-\frac{4\varepsilon_\delta}{c_0},
t_h+\frac{4\varepsilon_\delta}{c_0}\right]
\end{equation*}
is contained in $I_0$. Consequently, $q_\delta$ is negative at its left endpoint and positive at its right endpoint. The intermediate value theorem produces a zero in $I_\delta$, and the positive derivative barrier makes it unique.

For the rate, use $q_\delta(t_\delta)=0$ and the mean value theorem again. There is $\xi_\delta$ between $t_h$ and $t_\delta$ such that
\begin{equation*}
\begin{aligned}
\frac{c_0}{2}|t_\delta-t_h|
&\leq |q_\delta(t_\delta)-q_\delta(t_h)|\\
&=|q_\delta(t_h)|
\leq\varepsilon_\delta.
\end{aligned}
\end{equation*}
This is \eqref{ch16:equation:general-horizon-stability-rate}. The first inequality also uses \eqref{ch16:equation:general-horizon-derivative-barrier} on the segment between the two times.

For the area, write
\begin{equation}
\label{ch16:equation:detailed-general-area-factor}
A_\delta=\omega_{n-1}e^{(n-1)t_\delta}
v_\delta(t_\delta)^{(n-1)/\kappa_n}.
\end{equation}
The map $(t,v)\mapsto e^{(n-1)t}v^{(n-1)/\kappa_n}$ is smooth and locally Lipschitz. Its arguments satisfy
\begin{equation}
\label{ch16:equation:detailed-general-area-argument-error}
\begin{aligned}
|v_\delta(t_\delta)-v(t_h)|
&\leq|v_\delta(t_\delta)-v_\delta(t_h)|
+|v_\delta(t_h)-v(t_h)|\\
&\leq C|t_\delta-t_h|+\|v_\delta-v\|_{C^0(I_0)},
\end{aligned}
\end{equation}
where the first term uses the uniform local Lipschitz bound following from $C^1$ convergence. The local Lipschitz estimate now implies \eqref{ch16:equation:general-horizon-area-stability}.
\end{proof}

\begin{proposition}
\label{ch16:proposition:log-radial-quantitative-rates}
In addition to the hypotheses of Lemma \ref{ch16:lemma:log-radial-smoothing}, assume that $v$ is $C^2$ in a neighborhood of $t_h$ and that
\begin{equation}
\label{ch16:equation:log-radial-nondegenerate-horizon}
q'(t_h)>0.
\end{equation}
Then there are constants $K_0$ and $C$ such that, for every $k\geq K_0$, we obtain \begin{equation}
\label{ch16:equation:log-radial-quantitative-rates}
|t_k-t_h|\leq Ck^{-1},
\qquad
|A_k-A|\leq Ck^{-1},
\qquad
|m_{\mathrm{ADM}}(g_k)-m_{\mathrm{ADM}}(g)|
\leq Ck^{-1}.
\end{equation}
The constant depends on $v$, the horizon, the dimension, and the fixed mollifier $\eta$.
\end{proposition}
\begin{proof}
Since $q$ is $C^1$ near $t_h$, convolution commutes with the derivative and $q_k'\to q'$ uniformly on a smaller neighborhood. Writing $c_0:=q'(t_h)>0$, for all sufficiently large $k$ we have
\begin{equation}
\label{ch16:equation:detailed-quantitative-q-prime}
q_k'(t)\geq\frac{c_0}{2}
\qquad
\left(|t-t_h|\leq\delta_0\right).
\end{equation}
In particular the function $q_k$ has a unique zero in this interval, and the outermost zero $t_k$ from Lemma \ref{ch16:lemma:log-radial-smoothing} is that zero.

To estimate $q_k(t_h)$, use $q(t_h)=0$ and the Lipschitz constant $L_q$ of $q$ on a fixed neighborhood. Then
\begin{equation}
\label{ch16:equation:detailed-quantitative-q-at-horizon}
\begin{aligned}
|q_k(t_h)|
&=\left|\int_{\mathbb R}\eta_k(s)
\left(q(t_h-s)-q(t_h)\right)ds\right|\\
&\leq L_q\int_{\mathbb R}\eta_k(s)|s|\,ds
=\frac{L_q}{k}\int_{\mathbb R}\eta(y)|y|\,dy.
\end{aligned}
\end{equation}
By the mean value theorem and \eqref{ch16:equation:detailed-quantitative-q-prime}, there is $\xi_k$ between $t_h$ and $t_k$ such that
\begin{equation*}
-q_k(t_h)=q_k(t_k)-q_k(t_h)
=q_k'(\xi_k)(t_k-t_h).
\end{equation*}
The mean value identity and the preceding bound imply \begin{equation}
\label{ch16:equation:detailed-quantitative-time-rate}
|t_k-t_h|
\leq\frac{2}{c_0}|q_k(t_h)|
\leq Ck^{-1}.
\end{equation}

For the area, write $v_k(t_k)-v(t_h)$ as
\begin{equation}
\label{ch16:equation:detailed-quantitative-area-decomposition}
v_k(t_k)-v(t_h)
=\bigl(v_k(t_k)-v_k(t_h)\bigr)
+\bigl(v_k(t_h)-v(t_h)\bigr).
\end{equation}
The first term is bounded by $Ck^{-1}$ using the uniform local Lipschitz bound of $v_k$ and \eqref{ch16:equation:detailed-quantitative-time-rate}. The second term has the same mollifier estimate as \eqref{ch16:equation:detailed-quantitative-q-at-horizon}. Differentiating the explicit formula
\begin{equation*}
A_k=\omega_{n-1}e^{(n-1)t_k}v_k(t_k)^{(n-1)/\kappa_n}
\end{equation*}
shows that its local Lipschitz constant in $(t_k,v_k)$ is uniformly bounded. The two bounds imply $|A_k-A|\leq Ck^{-1}$.

For the mass, \eqref{ch16:equation:log-radial-mass-moment} and Taylor expansion of the exponential yield
\begin{equation}
\label{ch16:equation:detailed-quantitative-mass-moment}
\begin{aligned}
\mu_k-1
&=\int_{\mathbb R}\eta(y)
\left(e^{(n-2)y/k}-1\right)dy\\
&=\frac{n-2}{k}\int_{\mathbb R}\eta(y)y\,dy
+O(k^{-2}).
\end{aligned}
\end{equation}
Since $m_{\mathrm{ADM}}(g_k)-m_{\mathrm{ADM}}(g)=2a(\mu_k-1)$, this proves the third estimate in \eqref{ch16:equation:log-radial-quantitative-rates}. The proof also shows that the coefficient of $k^{-1}$ is computable from the first moment of $\eta$.
\end{proof}

\subsubsection{Divergence calibration and geometric admissibility}
\label{ch16:subsubsection:log-radial-calibration}
A positive-divergence normal field calibrates the regularized exterior and verifies its outermost-minimizing property.

\begin{lemma}
\label{ch16:lemma:log-radial-H2-verification}
For every sufficiently large $k$ we use the functions $v_k$ and $g_k$ and the time $t_k$ from Lemma \ref{ch16:lemma:log-radial-smoothing}. Set
\begin{equation}
\label{ch16:equation:log-radial-regularized-exterior}
E_k:=\{r\geq e^{t_k}\},
\qquad
\Sigma_k:=\partial E_k.
\end{equation}
Then $(E_k,g_k)$ satisfies every condition in \hyperref[ch16:hyp:geometric-admissibility]{H2}.
\end{lemma}
\begin{proof}
Since $t_k\to t_h$ and $t_-<t_h$ we have $E_k\subset M$ for all sufficiently large $k$. The expansion \eqref{ch16:equation:log-radial-smoothed-asymptotic} yields
\begin{equation}
\label{ch16:equation:detailed-H2-end-expansion}
u_k=1+a\mu_k r^{2-n}+O(r^{1-n}),
\qquad
\mu_k\longrightarrow1,
\end{equation}
with corresponding first- and second-derivative expansions. The metric $g_k$ is asymptotically flat with exponent $n-2$. Its scalar curvature is integrable on $E_k$ by the end estimate and smoothness on the compact part.

For completeness, let $\gamma:[0,T)\to E_k$ be a piecewise smooth curve which eventually leaves every compact set, and denote its radial coordinate by $r_\gamma$. The length satisfies
\begin{equation}
\label{ch16:equation:detailed-H2-radial-length-bound}
L_{g_k}(\gamma)
=\int_0^T u_k(\gamma)^{2/(n-2)}
\sqrt{\dot r_\gamma^2+r_\gamma^2|\dot\omega_\gamma|^2}\,dt
\geq\int_0^T u_k(\gamma)^{2/(n-2)}|\dot r_\gamma|\,dt.
\end{equation}
Choose $\rho_*>e^{t_k}$ such that $u_k(r)^{2/(n-2)}\geq1/2$ for every $r\geq\rho_*$, which is possible because $u_k\to1$. Properness of the divergent curve provides $T_*<T$ such that $r_\gamma(t)\geq\rho_*$ for every $t\geq T_*$. For every $S\in(T_*,T)$, the triangle inequality for the radial increment yields
\begin{equation}
\label{ch16:equation:detailed-H2-completeness-divergence}
L_{g_k}(\gamma)
\geq\frac12\int_{T_*}^S|\dot r_\gamma|\,dt
\geq\frac12\bigl(r_\gamma(S)-r_\gamma(T_*)\bigr).
\end{equation}
The right side tends to infinity as $S\to T$, and every divergent curve has infinite length. The other end of $E_k$ is its compact boundary $\Sigma_k$, which is already included. The metric is smooth on the full radial factor and admits a $C^{2,\eta}$ extension across $\Sigma_k$ for every $\eta\in(0,1)$.

Lemma \ref{ch16:lemma:log-radial-smoothing} establishes the superharmonic inequality
\begin{equation*}
-\left(v_k''+(n-2)v_k'\right)\geq0.
\end{equation*}
The scalar-curvature formula \eqref{ch16:equation:log-radial-scalar-curvature} implies $R_{g_k}\geq0$. At the selected time $t_k$, the identity $q_k(t_k)=0$ and \eqref{ch16:equation:log-radial-mean-curvature} imply $H_{g_k}(\Sigma_k)=0$. Thus the boundary is smooth and minimal. Lemma \ref{ch16:lemma:smooth-boundary-almost-minimizing} supplies constants $\beta_k$ and $r_{0,k}$ for its almost-minimizing property. These constants may depend on the fixed metric $g_k$, as permitted by \hyperref[ch16:hyp:geometric-admissibility]{H2}.

It remains to prove the outermost minimizing property. The vector field
\begin{equation}
\label{ch16:equation:detailed-H2-unit-normal}
\nu_k=u_k^{-2/(n-2)}\partial_r
\end{equation}
is $g_k$-unit. The divergence formula \eqref{ch16:equation:log-radial-H-from-area} and the sign $q_k>0$ after $t_k$ yield
\begin{equation}
\label{ch16:equation:detailed-H2-positive-divergence}
\operatorname{div}_{g_k}\nu_k=H_{g_k}>0
\qquad\text{on }\operatorname{int}E_k.
\end{equation}
Let $F$ be an exterior Caccioppoli set with $F\subset E_k$, and write $D:=E_k\setminus F$. The sets $F$ and $E_k$ share the same asymptotic end, and $D$ is bounded and has finite perimeter. The generalized Gauss--Green formula yields
\begin{equation}
\label{ch16:equation:log-radial-minimizing-calibration}
\begin{aligned}
\int_D H_{g_k}\,dV_{g_k}
&=\int_{\partial^*D}\nu_k\cdot n_D\,d\mathcal H_{g_k}^{n-1}\\
&\leq P_{g_k}(F)-A_k.
\end{aligned}
\end{equation}
The last step separates the inner flux $-A_k$ from the reduced boundary of $F$ and uses $|\nu_k|_{g_k}=1$ on every other component. Any common contact boundary cancels in the perimeter comparison. Since $D$ is bounded, the Gauss--Green calculation takes place directly on this region. It follows that
\begin{equation}
\label{ch16:equation:detailed-H2-minimizing}
P_{g_k}(F)\geq A_k+\int_D H_{g_k}\,dV_{g_k}
\geq A_k.
\end{equation}
Hence $\Sigma_k$ is a minimizing enclosure of itself.

If $P_{g_k}(F)=A_k$, then \eqref{ch16:equation:detailed-H2-minimizing} forces $\int_D H_{g_k}\,dV_{g_k}=0$. Strict positivity of the integrand implies $|D|_{g_k}=0$. Therefore $F=E_k$ up to a null set, and their canonical open representatives agree. The enclosure is unique and outermost, completing the verification of \hyperref[ch16:hyp:geometric-admissibility]{H2}.
\end{proof}

\subsubsection{Monotone energy and singular rigidity}
\label{ch16:subsubsection:log-radial-rigidity}
Both the smooth derivative and the singular jumps of a single energy enter the direct rigidity argument.

\begin{lemma}
\label{ch16:lemma:log-radial-energy}
Let $v$ be log-radially admissible. Define
\begin{equation}
\label{ch16:equation:log-radial-z-energy}
z(t):=e^{\kappa_nt}v(t),
\qquad
\mathcal E(t):=\kappa_n^2z(t)^2-z'(t)^2.
\end{equation}
At a singular time $\tau$, the one-sided values $\mathcal E(\tau\pm)$ are defined by substituting $z'(\tau\pm)$. Then $\mathcal E$ is nondecreasing between these one-sided limits on $[t_h,\infty)$, and
\begin{equation}
\label{ch16:equation:log-radial-energy-values}
\mathcal E(t_h)=\kappa_n^2z(t_h)^2,
\qquad
\lim_{t\to\infty}\mathcal E(t)=4\kappa_n^2a.
\end{equation}
The horizon area and mass satisfy
\begin{equation}
\label{ch16:equation:log-radial-energy-irreducible}
\mathcal I_n(A)=\frac12z(t_h)^2,
\qquad
2a\geq\mathcal I_n(A).
\end{equation}
Equality holds precisely when \eqref{ch16:equation:intrinsic-log-radial-rigidity} holds.
\end{lemma}
\begin{proof}
The functions $z$ and $z'$ are continuous on the regular region and have one-sided limits at every point of $\mathcal T$. Direct differentiation yields
\begin{equation}
\label{ch16:equation:detailed-energy-z-prime}
z'=e^{\kappa_nt}(v'+\kappa_nv)=e^{\kappa_nt}q
\end{equation}
and
\begin{equation}
\label{ch16:equation:detailed-energy-z-second}
\begin{aligned}
z''-\kappa_n^2z
&=e^{\kappa_nt}\left(v''+2\kappa_nv'+\kappa_n^2v\right)
-\kappa_n^2e^{\kappa_nt}v\\
&=e^{\kappa_nt}\left(v''+(n-2)v'\right).
\end{aligned}
\end{equation}
The distributional inequality in \eqref{ch16:equation:detailed-energy-z-second} includes the atomic terms described by Lemma \ref{ch16:lemma:log-radial-distributional-curvature}. At the regular horizon time we have $q(t_h)=0$, and $z'(t_h)=0$. For $t>t_h$, the sign condition implies $z'(t)>0$ on the regular region and for both one-sided derivatives at a singular time.

On a smooth interval $(a,b)\subset(t_h,\infty)$, differentiation of the energy yields
\begin{equation}
\label{ch16:equation:log-radial-energy-derivative}
\begin{aligned}
\mathcal E'
&=2\kappa_n^2zz'-2z'z''\\
&=2z'(\kappa_n^2z-z'')\\
&=2z'e^{\kappa_nt}
\left[-\left(v''+(n-2)v'\right)\right]\geq0.
\end{aligned}
\end{equation}
Substitution implies \eqref{ch16:equation:log-radial-energy-derivative} with every product term retained.

At a singular time $\tau>t_h$, the value $z(\tau)$ is unambiguous because $v$ is continuous. The jump in $z'$ is
\begin{equation}
\label{ch16:equation:detailed-z-jump}
z'(\tau+)-z'(\tau-)
=e^{\kappa_n\tau}\left(v'(\tau+)-v'(\tau-)\right)\leq0.
\end{equation}
Moreover, both one-sided values are positive because $q>0$ on both sides of $\tau$. Therefore
\begin{equation}
\label{ch16:equation:log-radial-energy-jump}
\begin{aligned}
\mathcal E(\tau+)-\mathcal E(\tau-)
&=\kappa_n^2z(\tau)^2-z'(\tau+)^2
-\kappa_n^2z(\tau)^2+z'(\tau-)^2\\
&=z'(\tau-)^2-z'(\tau+)^2\\
&=\bigl(z'(\tau-)-z'(\tau+)\bigr)
\bigl(z'(\tau-)+z'(\tau+)\bigr)\geq0.
\end{aligned}
\end{equation}
Both factors in the last product are nonnegative, which establishes the jump contribution \eqref{ch16:equation:log-radial-energy-jump}.

For $T>t_h$, let $\tau_1<\cdots<\tau_L$ be the singular times in $(t_h,T)$. Applying the smooth integral on each interval and adding the jumps yields
\begin{equation}
\label{ch16:equation:detailed-energy-finite-partition}
\begin{aligned}
\mathcal E(T)-\mathcal E(t_h)
={}&\int_{t_h}^{T}2z'e^{\kappa_nt}
\left[-\left(v''+(n-2)v'\right)_{\mathrm{reg}}\right]dt\\
&+\sum_{\ell=1}^L
\left(z'(\tau_\ell-)^2-z'(\tau_\ell+)^2\right)
\geq0.
\end{aligned}
\end{equation}
Applied to any $t_1<t_2$ in $[t_h,\infty)$, the same formula yields monotonicity across both regular intervals and singular times.

For the terminal value, \eqref{ch16:equation:log-radial-asymptotic} and $\kappa_n=(n-2)/2$ imply
\begin{equation}
\label{ch16:equation:detailed-z-terminal-expansion}
z=e^{\kappa_nt}+a e^{-\kappa_nt}
+O(e^{-(\kappa_n+1)t})
\end{equation}
and
\begin{equation}
\label{ch16:equation:detailed-z-prime-terminal-expansion}
z'=\kappa_ne^{\kappa_nt}-\kappa_na e^{-\kappa_nt}
+O(e^{-(\kappa_n+1)t}).
\end{equation}
The products involving the remainders are $O(e^{-t})$ after multiplication by the leading exponentially growing terms. Accordingly, expanding $\mathcal E$ yields
\begin{equation}
\label{ch16:equation:detailed-energy-terminal-computation}
\begin{aligned}
\mathcal E(t)
={}&\kappa_n^2\left(e^{2\kappa_nt}
+2a+a^2e^{-2\kappa_nt}\right)\\
&-\kappa_n^2\left(e^{2\kappa_nt}
-2a+a^2e^{-2\kappa_nt}\right)+o(1)\\
={}&4\kappa_n^2a+o(1).
\end{aligned}
\end{equation}
Together with $z'(t_h)=0$, this establishes \eqref{ch16:equation:log-radial-energy-values}.

The horizon area can now be expressed through $z$. Since $(n-1)/\kappa_n=2(n-1)/(n-2)$, equation \eqref{ch16:equation:log-radial-target-area} yields
\begin{equation}
\label{ch16:equation:detailed-irreducible-energy-computation}
\begin{aligned}
\mathcal I_n(A)
&=\frac12\left(
e^{(n-1)t_h}v(t_h)^{2(n-1)/(n-2)}
\right)^{(n-2)/(n-1)}\\
&=\frac12e^{(n-2)t_h}v(t_h)^2\\
&=\frac12e^{2\kappa_nt_h}v(t_h)^2
=\frac12z(t_h)^2.
\end{aligned}
\end{equation}
Combining this identity with the energy monotonicity yields
\begin{equation*}
\kappa_n^2z(t_h)^2
=\mathcal E(t_h)
\leq4\kappa_n^2a.
\end{equation*}
After division by $\kappa_n^2$ and multiplication by $1/2$, we obtain
\begin{equation*}
\mathcal I_n(A)=\frac12z(t_h)^2\leq2a=m_{\mathrm{ADM}}(g).
\end{equation*}

Suppose now that equality holds. Then $\mathcal E(t_h)=\lim_{t\to\infty}\mathcal E(t)$; \eqref{ch16:equation:detailed-energy-finite-partition} forces both the regular integral and every jump to vanish. At a singular time, positivity of $z'(\tau-)+z'(\tau+)$ upgrades \eqref{ch16:equation:log-radial-energy-jump} to
\begin{equation*}
z'(\tau+)=z'(\tau-).
\end{equation*}
Thus no singular time remains on the exterior. On the regular region we have $z'>0$, and the integral term vanishes. Therefore
\begin{equation*}
z''=\kappa_n^2z
\qquad(t>t_h).
\end{equation*}
The distribution is represented by a smooth solution, and the horizon condition $z'(t_h)=0$ establishes the unique solution
\begin{equation}
\label{ch16:equation:detailed-rigidity-cosh}
z(t)=z(t_h)\cosh(\kappa_n(t-t_h)),
\qquad t\geq t_h.
\end{equation}
Expanding the hyperbolic cosine yields
\begin{equation}
\label{ch16:equation:detailed-rigidity-cosh-exponents}
\begin{aligned}
z(t)={}&\frac{z(t_h)}2e^{-\kappa_nt_h}e^{\kappa_nt}
+\frac{z(t_h)}2e^{\kappa_nt_h}e^{-\kappa_nt}.
\end{aligned}
\end{equation}
Comparison with \eqref{ch16:equation:detailed-z-terminal-expansion} establishes the two equations
\begin{equation*}
\frac{z(t_h)}2e^{-\kappa_nt_h}=1,
\qquad
\frac{z(t_h)}2e^{\kappa_nt_h}=a.
\end{equation*}
They imply successively
\begin{equation*}
z(t_h)=2e^{\kappa_nt_h},
\qquad
a=e^{2\kappa_nt_h}=e^{(n-2)t_h}.
\end{equation*}
Finally, the identity $v=e^{-\kappa_nt}z$ together with \eqref{ch16:equation:detailed-rigidity-cosh-exponents} yields
\begin{equation*}
v(t)=1+a e^{-2\kappa_nt}
=1+a e^{-(n-2)t}
\qquad(t\geq t_h),
\end{equation*}
which is \eqref{ch16:equation:intrinsic-log-radial-rigidity}.

Conversely, suppose that this formula and the relation $a=e^{(n-2)t_h}$ hold. Then
\begin{equation*}
q(t)=\kappa_n\left(1-a e^{-(n-2)t}\right),
\qquad
z(t)=e^{\kappa_nt}+a e^{-\kappa_nt}.
\end{equation*}
The first formula confirms the horizon condition $q(t_h)=0$ and the positive sign afterward. The second implies $\mathcal E(t)=4\kappa_n^2a$ for every $t\geq t_h$. Hence the energy comparison is an equality, and \eqref{ch16:equation:log-radial-singular-metric} is the standard conformal Schwarzschild exterior with mass $2a$.
\end{proof}

\subsubsection{A nonzero surface-measure example}
\label{ch16:subsubsection:log-radial-shell-example}
An explicit one-shell profile exhibits a genuine curvature atom and a strictly positive Penrose defect.

\begin{proposition}
\label{ch16:proposition:explicit-shell-example}
Fix $a>0$, put $t_h=(n-2)^{-1}\log a$, and choose $s>t_h$. For $c\geq0$, define
\begin{equation}
\label{ch16:equation:explicit-shell-potential}
v_c(t):=1+a e^{-(n-2)t}
+c e^{-(n-2)\max(t,s)}.
\end{equation}
Then, for every $c$ in the explicit range $0<c<e^{(n-2)s}-a$, the function $v_c$ is log-radially admissible, its sphere $\{r=e^s\}$ is an essential singular hypersurface carrying nonzero distributional scalar-curvature measure, and its Penrose defect has the explicit positive value
\begin{equation}
\label{ch16:equation:explicit-shell-defect}
m_{\mathrm{ADM}}(g_c)-\mathcal I_n(A_c)
=2c\left(1-a e^{-(n-2)s}\right)>0.
\end{equation}
Its distinguished horizon time is
\begin{equation}
\label{ch16:equation:explicit-shell-horizon}
t_{h,c}=\frac1{n-2}\log\left(\frac{a}{1+c e^{-(n-2)s}}\right).
\end{equation}
\end{proposition}
\begin{proof}
The function $v_c$ is continuous, positive, and smooth away from $s$. Its derivative jump is
\begin{equation}
\label{ch16:equation:explicit-shell-derivative-jump}
v_c'(s+)-v_c'(s-)=-(n-2)c e^{-(n-2)s}<0.
\end{equation}
The function $v_c$ is harmonic on each of the two regions with respect to the radial operator $v''+(n-2)v'$: the term involving $\max(t,s)$ is constant for $t<s$ and is a radial harmonic potential for $t>s$. Thus \eqref{ch16:equation:log-radial-distributional-decomposition} and \eqref{ch16:equation:explicit-shell-derivative-jump} prove superharmonicity with a positive point mass at $s$.

Write $q_c=v_c'+\kappa_nv_c$. Direct calculation yields
\begin{equation}
\label{ch16:equation:explicit-shell-q-left}
q_c(t)=\kappa_n\left(1-a e^{-(n-2)t}\right)
+\kappa_nc e^{-(n-2)s}
\qquad(t<s),
\end{equation}
and
\begin{equation}
\label{ch16:equation:explicit-shell-q-right}
q_c(t)=\kappa_n\left(1-(a+c)e^{-(n-2)t}\right)
\qquad(t>s).
\end{equation}
Solving $q_c(t)=0$ on the left implies \eqref{ch16:equation:explicit-shell-horizon}. Since $1+c e^{-(n-2)s}>1$, we have $t_{h,c}<t_h<s$. Both one-sided expressions in \eqref{ch16:equation:explicit-shell-q-left} and \eqref{ch16:equation:explicit-shell-q-right} are strictly increasing in $t$. The upper bound on $c$ yields
\begin{equation*}
q_c(s+)=\kappa_n\left(1-(a+c)e^{-(n-2)s}\right)>0,
\end{equation*}
and continuity of $v_c$ together with \eqref{ch16:equation:explicit-shell-derivative-jump} yields
\begin{equation*}
q_c(s-)=q_c(s+)+(n-2)c e^{-(n-2)s}>0.
\end{equation*}
Therefore $q_c<0$ before $t_{h,c}$ and $q_c>0$ after $t_{h,c}$, including across the downward jump at $s$.

At infinity the mass coefficient in \eqref{ch16:equation:log-radial-asymptotic} is $a+c$, and $m_{\mathrm{ADM}}(g_c)=2(a+c)$. The singular sphere is essential because \eqref{ch16:equation:explicit-shell-derivative-jump} prevents a $C^1$ extension of the conformal factor. The same obstruction rules out a $C^2$ extension of the metric.

To compute the defect, we use the energy jump directly. Set $z_c=e^{\kappa_nt}v_c$ and let $\mathcal E_c$ be the energy from Lemma \ref{ch16:lemma:log-radial-energy}. The mass--area identity yields
\begin{equation}
\label{ch16:equation:detailed-shell-defect-energy}
\begin{aligned}
m_{\mathrm{ADM}}(g_c)-\mathcal I_n(A_c)
&=2(a+c)-\frac12z_c(t_{h,c})^2\\
&=\frac1{2\kappa_n^2}
\left(\mathcal E_c(\infty)-\mathcal E_c(t_{h,c})\right).
\end{aligned}
\end{equation}
The profile is harmonic on both sides of $s$; the smooth energy derivatives vanish. The entire energy difference is the single jump at $s$:
\begin{equation}
\label{ch16:equation:detailed-shell-single-energy-jump}
\mathcal E_c(\infty)-\mathcal E_c(t_{h,c})
=z_c'(s-)^2-z_c'(s+)^2.
\end{equation}
Using $z_c'=e^{\kappa_nt}q_c$ and the two expressions \eqref{ch16:equation:explicit-shell-q-left}--\eqref{ch16:equation:explicit-shell-q-right}, we obtain
\begin{equation}
\label{ch16:equation:detailed-shell-q-jump-squares}
\begin{aligned}
q_c(s-)&=\kappa_n\left(1-a e^{-(n-2)s}
+c e^{-(n-2)s}\right),\\
q_c(s+)&=\kappa_n\left(1-a e^{-(n-2)s}
-c e^{-(n-2)s}\right).
\end{aligned}
\end{equation}
The difference of their squares is
\begin{equation}
\label{ch16:equation:detailed-shell-q-square-difference}
q_c(s-)^2-q_c(s+)^2
=4\kappa_n^2c e^{-(n-2)s}
\left(1-a e^{-(n-2)s}\right).
\end{equation}
Multiplication by $e^{2\kappa_ns}$ implies
\begin{equation}
\label{ch16:equation:detailed-shell-energy-jump-value}
z_c'(s-)^2-z_c'(s+)^2
=4\kappa_n^2c\left(1-a e^{-(n-2)s}\right).
\end{equation}
The energy identity \eqref{ch16:equation:detailed-shell-defect-energy} implies
\begin{equation*}
m_{\mathrm{ADM}}(g_c)-\mathcal I_n(A_c)
=2c\left(1-a e^{-(n-2)s}\right).
\end{equation*}
The parameter range $0<c<e^{(n-2)s}-a$ makes the right side strictly positive. Consequently, \eqref{ch16:equation:explicit-shell-defect} holds with a strictly positive defect throughout this range.

\end{proof}

\begin{example}
\label{ch16:example:nondegenerate-log-radial-models}
For the Schwarzschild profile $v=1+a e^{-(n-2)t}$, equation \eqref{ch16:equation:detailed-isotropic-q} yields
\begin{equation}
\label{ch16:equation:nondegenerate-schwarzschild-q-prime}
q'(t)=2\kappa_n^2a e^{-(n-2)t},
\qquad
q'(t_h)=2\kappa_n^2>0.
\end{equation}
Thus Proposition \ref{ch16:proposition:log-radial-quantitative-rates} applies and implies $O(k^{-1})$ convergence of the horizon position, area, and mass. The same proposition applies to the shell profile \eqref{ch16:equation:explicit-shell-potential}. Indeed, its horizon lies to the left of $s$, and \eqref{ch16:equation:explicit-shell-q-left} yields
\begin{equation}
\label{ch16:equation:nondegenerate-shell-q-prime}
q_c'(t_{h,c})
=2\kappa_n^2a e^{-(n-2)t_{h,c}}>0.
\end{equation}
The derivative is computed on the regular side containing the horizon; the jump at $s$ does not enter the local nondegeneracy condition. These two families satisfy both the qualitative admissibility of Definition \ref{ch16:defn:log-radial-singular-class} and the quantitative hypothesis \eqref{ch16:equation:log-radial-nondegenerate-horizon}.
\end{example}

\subsubsection{Proof of the intrinsic singular theorem}
\label{ch16:subsubsection:proof-intrinsic-log-radial}
The intrinsic singular statement follows by combining the geometric admissibility of the smoothings with the energy argument on the original metric.

\begin{proof}[Proof of Theorem \ref{ch16:theorem:intrinsic-log-radial-penrose}]
We first verify every part of \hyperref[ch16:hyp:singular-setting]{H1}. Let $\mathcal T_M:=\mathcal T\cap[t_-,\infty)$. The associated singular set is
\begin{equation}
\label{ch16:equation:detailed-intrinsic-singular-set}
\mathcal S=\bigcup_{\tau\in\mathcal T_M}\{r=e^\tau\}.
\end{equation}
It is a finite disjoint union of compact closed two-sided spheres. Continuity and positivity of $v$ make $g$ continuous and positive definite on $M$, while smoothness away from $\mathcal T_M$ makes $g$ smooth on $M\setminus\mathcal S$.

Choose $R_0$ larger than $r_h$, larger than every singular radius in $\mathcal T_M$, and set
\begin{equation}
\label{ch16:equation:detailed-intrinsic-compact-core}
K:=\{r_-\leq r\leq R_0\}.
\end{equation}
Then $M\setminus K=\{r>R_0\}$ is identified with one Euclidean end. The expansion \eqref{ch16:equation:log-radial-asymptotic} yields
\begin{equation}
\label{ch16:equation:detailed-intrinsic-end-decay}
\begin{aligned}
&u=1+a r^{2-n}+O(r^{1-n}),\\
&\partial u=-(n-2)a r^{1-n}\nu+O(r^{-n}),\\
&\partial^2u=O(r^{-n}).
\end{aligned}
\end{equation}
Consequently, the metric $g$ satisfies Definition \ref{ch16:defn:asymptotically-flat-manifold} with decay exponent $n-2$, which is strictly larger than $(n-2)/2$.

For scalar-curvature integrability, the compact part $K\setminus\mathcal S$ is a finite union of smooth compact regions and has finite $L^1$ norm. On the end, \eqref{ch16:equation:log-radial-scalar-curvature} and \eqref{ch16:equation:detailed-intrinsic-end-decay} yield
\begin{equation}
\label{ch16:equation:detailed-intrinsic-scalar-integrability}
R_g=O(r^{-n-1}),
\qquad
|R_g|\,dV_g=O(r^{-2})\,dr\,d\Omega_{n-1}.
\end{equation}
The last expression is integrable at infinity. Thus $R_g\in L^1(M\setminus\mathcal S)$.

The compact inner boundary $\{r=r_-\}$ already belongs to $M$; there is no missing inner endpoint in the length metric. To verify completeness, let $\gamma:[0,T)\to M$ be a divergent curve with radial coordinate $r_\gamma$. On each compact parameter interval, parametrization by Euclidean arclength makes $r_\gamma$ Lipschitz and differentiable almost everywhere. Continuity of $u$ then establishes the radial estimate
\begin{equation}
\label{ch16:equation:detailed-intrinsic-radial-length}
L_g(\gamma)
\geq\int_0^T u(\gamma)^{2/(n-2)}|\dot r_\gamma|\,dt.
\end{equation}
Choose $\rho_*>r_h$ such that $u(r)^{2/(n-2)}\geq1/2$ whenever $r\geq\rho_*$. Since $\gamma$ leaves every compact set and the inner radial endpoint is compact, we may choose $T_*<T$ such that $r_\gamma(t)\geq\rho_*$ for all $t\geq T_*$. For every $S\in(T_*,T)$ it follows that
\begin{equation}
\label{ch16:equation:detailed-intrinsic-completeness-divergence}
L_g(\gamma)
\geq\frac12\int_{T_*}^S|\dot r_\gamma|\,dt
\geq\frac12\bigl(r_\gamma(S)-r_\gamma(T_*)\bigr)
\longrightarrow\infty
\qquad(S\to T).
\end{equation}
Thus the length metric is complete. This verifies \hyperref[ch16:hyp:singular-setting]{H1}. Lemma \ref{ch16:lemma:log-radial-geometric-identities} implies $m_{\mathrm{ADM}}(g)=2a$.

It remains to prove that the original $\Sigma$ is its own outermost minimizing enclosure. The radial vector field
\begin{equation}
\label{ch16:equation:detailed-intrinsic-unit-field}
\nu=u^{-2/(n-2)}\partial_r
\end{equation}
is continuous across every singular sphere because $u$ is continuous. It is smooth away from $\mathcal S$. Its distributional divergence is represented by the regular mean curvature and has no atomic part:
\begin{equation}
\label{ch16:equation:detailed-intrinsic-divergence}
\operatorname{div}_g\nu=H_g>0
\qquad\text{on }E\setminus\mathcal S.
\end{equation}
Here the sign follows from \eqref{ch16:equation:log-radial-mean-curvature} and $q>0$ after $t_h$.

Let $F$ be an exterior Caccioppoli set with $F\subset E$, and put $D:=E\setminus F$. Since both sets contain a common exterior of a compact ball, the difference $D$ is bounded and has finite perimeter. For a large radius $\rho$, write $D_\rho:=D\cap\{r<\rho\}$. The generalized Gauss--Green formula applied to the continuous piecewise smooth field $\nu$ yields
\begin{equation}
\label{ch16:equation:detailed-intrinsic-gg-truncated}
\int_{D_\rho}H_g\,dV_g
=\int_{\partial^*D_\rho}\nu\cdot n_{D_\rho}\,d\mathcal H_g^{n-1}.
\end{equation}
The inner boundary at $\Sigma$ has radial flux $-A$. The reduced boundary of $F$ contributes at most its area, and common contact portions cancel in the comparison. For all sufficiently large $\rho$, boundedness of $D$ implies $D_\rho=D$, and the artificial sphere $\{r=\rho\}$ does not intersect $\partial^*D_\rho$. The identity is independent of $\rho$ once $\rho$ is large enough, and it yields
\begin{equation}
\label{ch16:equation:detailed-intrinsic-gg-limit}
0\leq\int_D H_g\,dV_g
\leq P_g(F)-A.
\end{equation}
The singular analogue of \eqref{ch16:equation:log-radial-minimizing-calibration} shows that $\Sigma$ is a minimizing enclosure of itself.

If $P_g(F)=A$, then \eqref{ch16:equation:detailed-intrinsic-gg-limit} yields
\begin{equation*}
\int_D H_g\,dV_g=0.
\end{equation*}
Because $H_g>0$ almost everywhere in $E$, this forces $|D|_g=0$. The canonical open representative of $F$ equals $E$. Hence no different minimizing enclosure exists, and $\Sigma$ is outermost.

For the approximating sequence, Lemma \ref{ch16:lemma:log-radial-smoothing} constructs $v_k$ and $t_k$, and the metrics $g_k$. It proves
\begin{equation}
\label{ch16:equation:detailed-intrinsic-final-limits}
m_{\mathrm{ADM}}(g_k)=2a\mu_k\longrightarrow2a,
\qquad
A_k\longrightarrow A.
\end{equation}
Lemma \ref{ch16:lemma:log-radial-H2-verification} verifies nonnegativity of scalar curvature, minimality, almost-minimizing, the extension across $\Sigma_k$, and the outermost minimizing property. Part (i) follows, and Theorem \ref{ch16:theorem:singular-penrose-nd} applies to the sequence.

Finally, Lemma \ref{ch16:lemma:log-radial-energy} establishes the sharp inequality directly on the original singular metric. Its proof uses the distribution superharmonicity, the sign of $q$, and the energy jump at every singular sphere. The same lemma proves that equality is equivalent to
\begin{equation*}
v(t)=1+a e^{-(n-2)t}
\quad(t\geq t_h),
\qquad a=e^{(n-2)t_h}.
\end{equation*}
Under this formula, \eqref{ch16:equation:log-radial-singular-metric} is the conformal Schwarzschild metric on $E$, which yields parts (ii) and (iii).
\end{proof}

\subsection{Three-Dimensional Signed-Defect Penrose Limits}
\label{ch16:section:singular-penrose}
The smooth proof uses three asymptotically stable objects: ADM mass, horizon area, and Hawking-mass monotonicity. Double-layer regularization controls the first object exactly. The second and third require separate hypotheses. This section formulates those hypotheses and proves the singular Penrose inequality by a diagonal limit.

\subsubsection{Regularized horizons and diagonal sequences}
\label{ch16:subsection:regularized-horizons}
Let $(E^3,g)$ have compact singular hypersurfaces $\mathcal S$ disjoint from the regular horizon $\Sigma=\partial E$. For the regularized metric $g_{\epsilon,R}$ of Definition \ref{ch16:defn:regularized-metric}, denote by $\Sigma_{\epsilon,R}$ a connected outermost minimal boundary in the chosen end, whenever it exists. Write
\begin{equation*}
A_{\epsilon,R}:=|\Sigma_{\epsilon,R}|_{g_{\epsilon,R}},
\qquad
m_{\epsilon,R}:=m_{\mathrm{ADM}}(g_{\epsilon,R}).
\end{equation*}
The regularized metrics are smooth, complete, and asymptotically flat in the fixed chart. Theorem \ref{ch16:theorem:series-ii-mass-law} with $\alpha=3$ establishes the exact fixed-parameter mass law
\begin{equation}
\label{ch16:equation:singular-penrose-mass-scaling}
m_{\epsilon,R}=(1-R^{-3})^2m_{\mathrm{ADM}}(g).
\end{equation}
Theorem \ref{ch16:theorem:adm-mass-well-defined-singular} separately establishes the limiting mass continuity as $R\to\infty$.
For the signed-defect branch, we fix a diagonal sequence $(\epsilon_j,R_j)$ with $\epsilon_j\to0$ and $R_j\to\infty$. When the Bochner and layer-flux errors satisfy their separate iterated hypotheses, Lemma \ref{ch16:lemma:diagonal-subsequence-selection} supplies such a sequence on which those errors vanish. Every subsequent hypothesis, including horizon-area convergence and the vanishing flow defect, is imposed on this same selected sequence. We impose the horizon-area convergence
\begin{equation}
\label{ch16:equation:regularized-area-convergence}
A_j:=A_{\epsilon_j,R_j}\longrightarrow A:=|\Sigma|_g.
\end{equation}
Area convergence is a separate compact-interior input, while the mass flux is determined at infinity.

\subsubsection{Approximate Penrose inequalities}
\label{ch16:subsection:approximate-penrose}
Before taking any parameter limit, we quantify how a signed scalar-curvature defect weakens the smooth Penrose comparison.
\begin{proposition}
\label{ch16:proposition:approximate-penrose}
For each regularized metric whose connected boundary $\Sigma_{\epsilon,R}$ is minimal and whose weak flow exhausts the exterior and satisfies the terminal bound \eqref{ch16:equation:uniform-terminal-control}, we obtain
\begin{equation}
\label{ch16:equation:approximate-penrose}
m_{\epsilon,R}
\geq\sqrt{\frac{A_{\epsilon,R}}{16\pi}}
-c_0\mathcal D_{\epsilon,R},
\qquad c_0=(64\pi^{3/2})^{-1}.
\end{equation}
If $R_{g_{\epsilon,R}}\geq0$, the last term is absent and \eqref{ch16:equation:approximate-penrose} is the exact smooth Penrose inequality.
\end{proposition}
\begin{remark}
\label{ch16:remark:flow-defect-automatic}
If $R_{g_{\epsilon,R}}\geq0$, then
\begin{equation*}
R_{g_{\epsilon,R}}^-=0,
\qquad \mathcal D_{\epsilon,R}=0,
\end{equation*}
and \eqref{ch16:equation:uniform-terminal-control} is the Huisken--Ilmanen terminal estimate. By contrast, the pointwise bound obeys
\begin{equation*}
R_{g_{\epsilon,R}}\geq-C\epsilon
\quad\not\Longrightarrow\quad
\mathcal D_{\epsilon_j,R_j}\to0,
\end{equation*}
because $\mathcal D_{\epsilon,R}$ also involves the flow time, leaf area, and location of the negative-curvature support. The vanishing-defect assumption controls the flow time, leaf area, and negative-curvature support jointly.
\end{remark}
\begin{proof}
Fix a regularization parameter and write $\Sigma_t:=\Sigma_{t;\epsilon,R}$. We first suppose that $[0,T]$ contains finitely many jumps and choose a decomposition $0=a_0<b_0<a_1<b_1<\cdots<a_L<b_L=T$ into smooth intervals, with the jump times included among the endpoints. The one-sided notation $\Sigma_{a_\ell^+}$ and $\Sigma_{b_\ell^-}$ distinguishes the two boundaries at a jump.

On the smooth interval $(a_\ell,b_\ell)$, equation \eqref{ch16:equation:hawking-integrated-defect} yields
\begin{equation}
\label{ch16:equation:detailed-signed-interval}
\begin{aligned}
&m_H(\Sigma_{b_\ell^-})-m_H(\Sigma_{a_\ell^+})\\
&\qquad\geq
-\frac{A_{\epsilon,R}^{1/2}}{64\pi^{3/2}}
\int_{a_\ell}^{b_\ell}e^{t/2}
\int_{\Sigma_t}R_{g_{\epsilon,R}}^-\,dA_t\,dt.
\end{aligned}
\end{equation}
The area law $A_t=A_{\epsilon,R}e^t$ has already been used to obtain the exponential factor. At every jump time $b_\ell$, Lemma \ref{ch16:lemma:jump-area-curvature} yields
\begin{equation}
\label{ch16:equation:detailed-signed-jump}
\Delta_\ell m_H
:=m_H(\Sigma_{b_\ell^+})-m_H(\Sigma_{b_\ell^-})\geq0.
\end{equation}

Add \eqref{ch16:equation:detailed-signed-interval} over $\ell$ and then add the jump increments. The resulting telescoping sum is
\begin{equation}
\label{ch16:equation:detailed-signed-telescope}
\begin{aligned}
&m_H(\Sigma_T)-m_H(\Sigma_0)
-\sum_{\ell=0}^{L-1}\Delta_\ell m_H\\
&\qquad\geq
-\frac{A_{\epsilon,R}^{1/2}}{64\pi^{3/2}}
\int_0^T e^{t/2}\int_{\Sigma_t}R_{g_{\epsilon,R}}^-\,dA_t\,dt.
\end{aligned}
\end{equation}
Since the jump sum is nonnegative, discarding it preserves the inequality. With
\begin{equation*}
\mathcal D_T
:=A_{\epsilon,R}^{1/2}\int_0^T e^{t/2}
\int_{\Sigma_t}R_{g_{\epsilon,R}}^-\,dA_t\,dt,
\end{equation*}
we obtain
\begin{equation}
\label{ch16:equation:detailed-signed-finite-time}
m_H(\Sigma_T)\geq m_H(\Sigma_0)-c_0\mathcal D_T,
\qquad c_0=(64\pi^{3/2})^{-1}.
\end{equation}
For countably many jump times, we use the same inequalities in Radon-measure form. On the smooth-time part, \eqref{ch16:equation:detailed-signed-interval} yields
\begin{equation}
\label{ch16:equation:detailed-signed-measure-smooth}
d\bigl(m_H(\Sigma_t)\bigr)
\geq-\frac{A_{\epsilon,R}^{1/2}e^{t/2}}{64\pi^{3/2}}
\left(\int_{\Sigma_t}R_{g_{\epsilon,R}}^-\,dA_t\right)dt.
\end{equation}
At every jump, \eqref{ch16:equation:detailed-signed-jump} supplies a nonnegative atom. Evaluating these measures on $(0,T)$ and discarding the nonnegative jump measure implies \eqref{ch16:equation:detailed-signed-finite-time}. The measure formulation remains valid when jump times accumulate. It establishes the measure-theoretic weak-flow form of the smooth calculation and the minimizing-hull estimate \cite[H$^2$ Growth Formula 5.7 and Geroch Monotonicity Formula 5.8]{ch05:HuiskenIlmanen2001}.

The initial boundary is minimal; \eqref{ch16:equation:hawking-mass-definition} yields
\begin{equation*}
m_H(\Sigma_0)=\sqrt{\frac{A_{\epsilon,R}}{16\pi}}.
\end{equation*}

The integrand defining $\mathcal D_T$ is nonnegative. Monotone convergence implies $\mathcal D_T\uparrow\mathcal D_{\epsilon,R}$, including the case in which the total defect is infinite. If $\mathcal D_{\epsilon,R}=\infty$, the stated inequality is automatic. If it is finite, taking the upper limit in \eqref{ch16:equation:detailed-signed-finite-time} yields
\begin{equation}
\label{ch16:equation:detailed-signed-terminal-limsup}
\limsup_{T\to\infty}m_H(\Sigma_T)
\geq\sqrt{\frac{A_{\epsilon,R}}{16\pi}}
-c_0\mathcal D_{\epsilon,R}.
\end{equation}
Monotone convergence applies to $\mathcal D_T$, while the upper limit is taken for $m_H$.

Finally, the admissibility condition \eqref{ch16:equation:uniform-terminal-control} states
\begin{equation*}
m_{\epsilon,R}\geq\limsup_{T\to\infty}m_H(\Sigma_T).
\end{equation*}
Combining this with \eqref{ch16:equation:detailed-signed-terminal-limsup} yields
\begin{equation*}
m_{\epsilon,R}
\geq\sqrt{\frac{A_{\epsilon,R}}{16\pi}}
-c_0\mathcal D_{\epsilon,R},
\end{equation*}
which is \eqref{ch16:equation:approximate-penrose}. If $R_{g_{\epsilon,R}}\geq0$, then $R_{g_{\epsilon,R}}^-=0$ pointwise; $\mathcal D_T=0$ for every $T$ and $\mathcal D_{\epsilon,R}=0$. The last term vanishes.
\end{proof}

\begin{corollary}
\label{ch16:corollary:nonnegative-regularization-penrose}
Suppose that the fixed end satisfies $\tau\geq1$ in dimension three, that $R_{g_{\epsilon,R}}\geq0$, and that $\Sigma_{\epsilon,R}$ is a connected outermost, strictly outer-minimizing boundary admitting the Huisken--Ilmanen weak flow with its terminal estimate. Then
\begin{equation*}
(1-R^{-3})^2m_{\mathrm{ADM}}(g)
\geq\sqrt{\frac{A_{\epsilon,R}}{16\pi}}.
\end{equation*}
\end{corollary}
\begin{proof}
Since $R_{g_{\epsilon,R}}\geq0$, its negative part vanishes on every flow leaf. Definition \ref{ch16:defn:flow-defect-condition} implies
\begin{equation}
\label{ch16:equation:detailed-nonnegative-defect-zero}
\mathcal D_{\epsilon,R}
=A_{\epsilon,R}^{1/2}\int_0^\infty e^{t/2}
\left(\int_{\Sigma_{t;\epsilon,R}}0\,dA_t\right)dt=0.
\end{equation}
The assumed connected strictly outer-minimizing boundary and the weak-flow terminal estimate place the regularized exterior within Proposition \ref{ch16:proposition:approximate-penrose}. Its inequality reduces to
\begin{equation}
\label{ch16:equation:detailed-nonnegative-regularized-penrose}
m_{\epsilon,R}\geq\sqrt{\frac{A_{\epsilon,R}}{16\pi}}.
\end{equation}
The exact mass law \eqref{ch16:equation:singular-penrose-mass-scaling} yields
\begin{equation*}
m_{\epsilon,R}=(1-R^{-3})^2m_{\mathrm{ADM}}(g).
\end{equation*}
Inserting this identity into \eqref{ch16:equation:detailed-nonnegative-regularized-penrose} establishes the displayed conclusion. The parameter $\tau\geq1$ ensures that the fixed-end weak-flow theorem used for the terminal estimate has its stated asymptotic hypotheses.
\end{proof}

\subsubsection{The three-dimensional signed-defect limit}
\label{ch16:subsection:proof-singular-penrose}
Under the stated defect hypothesis, the selected diagonal sequence makes the mass factor tend to one and the integrated curvature error vanish.

\begin{proof}[Proof of Theorem \ref{ch16:theorem:singular-penrose}]
Fix the admissible diagonal sequence $(\epsilon_j,R_j)$ and define
\begin{equation*}
b_j:=1-R_j^{-3},
\qquad
m:=m_{\mathrm{ADM}}(g),
\qquad
A:=|\Sigma|_g,
\qquad
D_j:=\mathcal D_{\epsilon_j,R_j}.
\end{equation*}
For every $j$, Proposition \ref{ch16:proposition:approximate-penrose} applies to the regularized weak flow. Substituting the exact mass law \eqref{ch16:equation:singular-penrose-mass-scaling} yields
\begin{equation}
\label{ch16:equation:singular-penrose-diagonal}
b_j^2m\geq\sqrt{\frac{A_j}{16\pi}}-c_0D_j,
\qquad c_0=(64\pi^{3/2})^{-1}.
\end{equation}
The estimate \eqref{ch16:equation:singular-penrose-diagonal} already incorporates the terminal upper bound.

The three limits are evaluated separately. First, we obtain \begin{equation}
\label{ch16:equation:detailed-singular-mass-factor}
1-b_j=R_j^{-3}\longrightarrow0,
\qquad b_j^2\longrightarrow1.
\end{equation}
Second, the area hypothesis implies $A_j\to A$. Since the horizon has positive area, continuity of the square root can be written explicitly as
\begin{equation}
\label{ch16:equation:detailed-singular-area-continuity}
\left|\sqrt{\frac{A_j}{16\pi}}-\sqrt{\frac{A}{16\pi}}\right|
=\frac{|A_j-A|}{4\pi^{1/2}\left(\sqrt{A_j}+\sqrt A\right)}
\longrightarrow0.
\end{equation}
Third, the admissibility condition \eqref{ch16:equation:vanishing-flow-defect} asserts $D_j\to0$.

For a direct estimate, fix $\eta>0$. For all sufficiently large $j$, the three preceding limits imply
\begin{equation*}
b_j^2m\leq m+\eta,
\qquad
\sqrt{\frac{A_j}{16\pi}}\geq\sqrt{\frac{A}{16\pi}}-\eta,
\qquad
c_0D_j\leq\eta.
\end{equation*}
The bounds above and \eqref{ch16:equation:singular-penrose-diagonal} imply the two-sided estimate
\begin{equation*}
m+\eta\geq b_j^2m
\geq\sqrt{\frac{A_j}{16\pi}}-c_0D_j
\geq\sqrt{\frac{A}{16\pi}}-2\eta.
\end{equation*}
Thus $m+\eta\geq\sqrt{A/(16\pi)}-2\eta$ for all sufficiently large $j$. Letting $\eta\to0$ yields
\begin{equation*}
m\geq\sqrt{\frac{A}{16\pi}},
\end{equation*}
which is the desired inequality. Equivalently, one may apply the three continuous limits directly to \eqref{ch16:equation:singular-penrose-diagonal}; the preceding estimate records why that operation is justified.

If every regularized scalar curvature is nonnegative, then $R_{g_{\epsilon_j,R_j}}^-=0$ for every $j$ and every flow leaf. The defining integral \eqref{ch16:equation:flow-defect-regularized} implies $D_j=0$, proving the final assertion. The numerical limit combines mass, area, and defect convergence. In the associated harmonic mass identities, Bochner compactness controls the harmonic frame and the singular-layer flux hypothesis controls the truncation error.
\end{proof}

\subsubsection{Ricci and scalar branches}
\label{ch16:subsection:singular-curvature-branches}
The regularization hypotheses can be organized in the same two branches as the positive mass theory.

\begin{corollary}
\label{ch16:corollary:singular-penrose-ricci}
Assume the structural hypotheses of Theorem \ref{ch16:theorem:singular-penrose} in dimension three with $\tau>1$, together with $\operatorname{Ric}_g\geq0$ on the regular domain and
\begin{equation*}
\operatorname{Ric}_{g_{\epsilon,R}}\geq-C\epsilon\,g_{\epsilon,R}.
\end{equation*}
Then $R_{g_{\epsilon,R}}\geq-3C\epsilon$. If, in addition, the horizon existence and area convergence, weak-flow terminal control, and vanishing flow-defect hypotheses of Theorem \ref{ch16:theorem:singular-penrose} hold on one diagonal sequence, the singular Penrose inequality follows.
\end{corollary}
\begin{proof}
Choose a local orthonormal frame $\{e_a\}_{a=1}^3$ for $g_{\epsilon,R}$. Taking the trace of the assumed Ricci lower bound yields
\begin{equation}
\label{ch16:equation:detailed-ricci-trace-defect}
R_{g_{\epsilon,R}}
=\sum_{a=1}^3\operatorname{Ric}_{g_{\epsilon,R}}(e_a,e_a)
\geq-3C\epsilon.
\end{equation}
Thus the negative part satisfies the pointwise estimate
\begin{equation}
\label{ch16:equation:detailed-ricci-negative-part}
0\leq R_{g_{\epsilon,R}}^-\leq3C\epsilon.
\end{equation}
The pointwise bound identifies the scalar defect. Its flow-time integral is controlled by the separate hypothesis $\mathcal D_{\epsilon_j,R_j}\to0$ along the selected diagonal sequence.

The remaining assumptions include horizon existence, area convergence, weak-flow existence, and terminal control. Theorem \ref{ch16:theorem:singular-penrose} applies on the selected diagonal sequence and yields
\begin{equation*}
m_{\mathrm{ADM}}(g)\geq\sqrt{\frac{|\Sigma|_g}{16\pi}}.
\end{equation*}
The condition $\tau>1$ is the three-dimensional specialization of the integrable Ricci-error hypothesis $\tau>n-2$ used elsewhere in this section.
\end{proof}

\begin{corollary}
\label{ch16:corollary:singular-penrose-scalar}
Assume the structural hypotheses of Theorem \ref{ch16:theorem:singular-penrose}, together with
\begin{equation*}
R_{g_{\epsilon,R}}\geq-C\epsilon.
\end{equation*}
Under the same horizon-area and weak-flow admissibility hypotheses on one diagonal sequence, the singular Penrose inequality holds. If the regularized scalar curvature is nonnegative, the flow-defect hypothesis is automatic.
\end{corollary}
\begin{proof}
The pointwise scalar lower bound yields
\begin{equation}
\label{ch16:equation:detailed-scalar-negative-part}
R_{g_{\epsilon,R}}^-=\max\{0,-R_{g_{\epsilon,R}}\}
\leq C\epsilon.
\end{equation}
The selected diagonal sequence also has convergent horizon areas, admissible weak flows, terminal control, and vanishing integrated defect. Hence every hypothesis of Theorem \ref{ch16:theorem:singular-penrose} is satisfied, and its conclusion is
\begin{equation*}
m_{\mathrm{ADM}}(g)\geq\sqrt{\frac{|\Sigma|_g}{16\pi}}.
\end{equation*}
If $R_{g_{\epsilon,R}}\geq0$ for every parameter, then the left side of \eqref{ch16:equation:detailed-scalar-negative-part} is identically zero. The defining integral \eqref{ch16:equation:flow-defect-regularized} implies $\mathcal D_{\epsilon,R}=0$ for every parameter, so that the diagonal defect condition holds automatically.
\end{proof}

\subsubsection{Multiple and isolated singularities}
\label{ch16:subsection:singular-components}
If $\mathcal S=\bigcup_{i=1}^k\mathcal H_i$ is a finite disjoint union of compact closed hypersurfaces, the cutoffs can be chosen with pairwise disjoint transition layers. The multi-layer function is
\begin{equation}
\label{ch16:equation:penrose-multilayer}
\Psi_{\epsilon,R}=\varphi_R\prod_{i=1}^k\chi_{\epsilon,i}.
\end{equation}
All curvature and flow defects become finite sums over the layers. If the summed defects satisfy the same diagonal limit and the horizon remains in the regular exterior, Theorem \ref{ch16:theorem:singular-penrose} applies with the same area constant.

For an isolated point $p$ at which the metric admits a $C^2$ extension, one replaces $\chi_\epsilon$ by
\begin{equation*}
\chi_\epsilon^p=\theta\left(\frac{d_{g,p}-\epsilon}{\epsilon}\right),
\qquad \psi_{\epsilon,R}^p=\varphi_R\chi_\epsilon^p.
\end{equation*}
Euclidean-type volume growth $\operatorname{Vol}(B_r(p))=O(r^n)$ establishes the point-layer energy estimate $O(\epsilon^{n-2})$, which vanishes for $n=3$. For the associated point-singular regularization, the same mass law and limiting Penrose argument apply, provided the regularized connected horizons exist with convergent areas and the corresponding flows satisfy the terminal and vanishing-defect conditions. As in the smooth theorem, the geometric input and curvature sign assumptions concern the original exterior. A $C^2$ extension makes the point removable; in this case the cutoff calculation tests the point-layer energy, while an essential geometric singularity is absent.

\begin{proposition}
\label{ch16:proposition:layered-defect-localization}
Let $U_1,\dots,U_N$ be pairwise disjoint open neighborhoods of the singular hypersurfaces, and choose an open $U_\infty$ on the fixed asymptotic end whose closure is disjoint from their union. Suppose that the negative scalar-curvature part is decomposed as
\begin{equation}
\label{ch16:equation:layered-defect-pointwise}
\begin{aligned}
R_{g_{\epsilon,R}}^-
&=R_{\epsilon,R}^{\infty}+\sum_{i=1}^NR_{\epsilon,R}^{i},\\
\operatorname{supp}R_{\epsilon,R}^{i}&\subset U_i,\\
\operatorname{supp}R_{\epsilon,R}^{\infty}&\subset U_\infty,\\
R_{\epsilon,R}^{\sigma}&\geq0
\quad\text{for every }\sigma\in\{\infty,1,\dots,N\}.
\end{aligned}
\end{equation}
Then the weak-flow defect in \eqref{ch16:equation:flow-defect-regularized} satisfies the exact identity
\begin{equation}
\label{ch16:equation:layered-defect-exact-sum}
\mathcal D_{\epsilon,R}
=\mathcal D_{\epsilon,R}^{\infty}
+\sum_{i=1}^N\mathcal D_{\epsilon,R}^{i},
\end{equation}
where
\begin{equation}
\label{ch16:equation:layered-defect-components}
\mathcal D_{\epsilon,R}^{\sigma}
:=A_{\epsilon,R}^{1/2}\int_0^\infty e^{t/2}
\int_{\Sigma_{t;\epsilon,R}}R_{\epsilon,R}^{\sigma}\,dA_t\,dt
\end{equation}
for $\sigma\in\{\infty,1,\dots,N\}$. In particular, if every component tends to zero on a diagonal sequence, then the total defect tends to zero.
\end{proposition}
\begin{proof}
For each fixed $t$, substitute \eqref{ch16:equation:layered-defect-pointwise} into the surface integral and use linearity:
\begin{equation}
\label{ch16:equation:detailed-layered-surface-split}
\int_{\Sigma_{t;\epsilon,R}}R_{g_{\epsilon,R}}^-\,dA_t
=\int_{\Sigma_{t;\epsilon,R}}R_{\epsilon,R}^{\infty}\,dA_t
+\sum_{i=1}^N\int_{\Sigma_{t;\epsilon,R}}R_{\epsilon,R}^{i}\,dA_t.
\end{equation}
Because the decomposition is a sum of functions, multiplication by the common positive factor $A_{\epsilon,R}^{1/2}e^{t/2}$ and integration over $t$ act termwise. Fubini--Tonelli applies because every term is nonnegative. The result is
\begin{equation*}
\begin{aligned}
\mathcal D_{\epsilon,R}
={}&A_{\epsilon,R}^{1/2}\int_0^\infty e^{t/2}
\int_{\Sigma_{t;\epsilon,R}}R_{\epsilon,R}^{\infty}\,dA_t\,dt\\
&+\sum_{i=1}^N A_{\epsilon,R}^{1/2}\int_0^\infty e^{t/2}
\int_{\Sigma_{t;\epsilon,R}}R_{\epsilon,R}^{i}\,dA_t\,dt,
\end{aligned}
\end{equation*}
which is \eqref{ch16:equation:layered-defect-exact-sum}. The support restrictions identify each term with the corresponding singular layer or with the outer region. For the final assertion, the finite sum and the nonnegative terms satisfy
\begin{equation}
\label{ch16:equation:detailed-layered-defect-sum-limit}
0\leq\mathcal D_{\epsilon_j,R_j}
=\mathcal D_{\epsilon_j,R_j}^{\infty}
+\sum_{i=1}^N\mathcal D_{\epsilon_j,R_j}^{i}
\longrightarrow0
\end{equation}
whenever all $N+1$ components tend to zero.
\end{proof}

\begin{theorem}
\label{ch16:lemma:point-layer-penrose-estimate}
For an isolated point singularity admitting a $C^2$ extension at $p$ and having Euclidean-type volume growth $\operatorname{Vol}_g(B_r(p))=O(r^n)$, the cutoff $\chi_\epsilon^p$ satisfies
\begin{equation}
\label{ch16:equation:point-layer-penrose-energy}
\int_{B_{2\epsilon}(p)}|\nabla_g\chi_\epsilon^p|^2\,dV_g
=O(\epsilon^{n-2}).
\end{equation}
In particular, for $n=3$ this energy is $O(\epsilon)$ and tends to zero.
\end{theorem}
\begin{proof}
By the definition of $\chi_\epsilon^p$, we have
\begin{equation}
\label{ch16:equation:detailed-point-gradient-chain}
\nabla_g\chi_\epsilon^p
=\epsilon^{-1}\theta'\left(\frac{d_{g,p}-\epsilon}{\epsilon}\right)
\nabla_gd_{g,p}.
\end{equation}
The function $\theta'$ vanishes outside $(0,1)$. Hence the gradient is supported in
\begin{equation}
\label{ch16:equation:detailed-point-support}
\operatorname{supp}\nabla\chi_\epsilon^p
\subset B_{2\epsilon}(p)\setminus B_\epsilon(p).
\end{equation}
On that annulus, the $C^2$ extension at $p$ implies $|\nabla_gd_{g,p}|_g=1$ in normal coordinates. Since $\theta'$ is bounded, there is a constant $C_0$ such that
\begin{equation}
\label{ch16:equation:detailed-point-gradient-bound}
|\nabla_g\chi_\epsilon^p|_g
\leq C_0\epsilon^{-1}
\mathbf 1_{B_{2\epsilon}(p)\setminus B_\epsilon(p)}.
\end{equation}
Squaring and integrating implies
\begin{equation}
\label{ch16:equation:detailed-point-energy-computation}
\begin{aligned}
\int_M|\nabla_g\chi_\epsilon^p|_g^2\,dV_g
&=\int_{B_{2\epsilon}(p)\setminus B_\epsilon(p)}
|\nabla_g\chi_\epsilon^p|_g^2\,dV_g\\
&\leq C_0^2\epsilon^{-2}
\operatorname{Vol}_g(B_{2\epsilon}(p)\setminus B_\epsilon(p)).
\end{aligned}
\end{equation}
The assumed Euclidean-type volume growth supplies a constant $C_1$ with
\begin{equation*}
\operatorname{Vol}_g(B_{2\epsilon}(p)\setminus B_\epsilon(p))
\leq C_1(2\epsilon)^n.
\end{equation*}
Substitution yields
\begin{equation*}
\int_M|\nabla_g\chi_\epsilon^p|_g^2\,dV_g
\leq C_0^2C_1 2^n\epsilon^{n-2}.
\end{equation*}
The estimate \eqref{ch16:equation:point-layer-penrose-energy} follows. In dimension three the right side is $8C_0^2C_1\epsilon$, which tends to zero as $\epsilon\to0$.
\end{proof}

\begin{remark}\label{ch16:subsection:singular-penrose-rigidity}
Rigidity in the singular limit requires convergence of the weak-flow geometry in addition to the mass--area limits.
The hypotheses of Theorem \ref{ch16:theorem:singular-penrose} yield
\begin{equation*}
m_{\mathrm{ADM}}(g)-\sqrt{\frac{|\Sigma|_g}{16\pi}}\geq0.
\end{equation*}
When the regularized weak flows converge together with their Hessians and second fundamental forms, curvature continuation across the singular set can transport the identities of Section \ref{ch16:section:penrose-rigidity} to the limit and produce a Schwarzschild exterior. Under these mass, area, and defect hypotheses, the limiting argument establishes the displayed mass-area inequality.
\end{remark}

\begin{remark}\label{ch16:subsection:final-interpretation}
The limiting mass--area comparison takes the form
\begin{equation*}
\begin{aligned}
m_{\mathrm{ADM}}(g)
&=\lim_{j\to\infty}(1-R_j^{-3})^{-2}m_{\epsilon_j,R_j}\\
&\geq\limsup_{j\to\infty}(1-R_j^{-3})^{-2}
\left(\sqrt{\frac{A_j}{16\pi}}-c_0D_j\right)
=\sqrt{\frac{|\Sigma|_g}{16\pi}},
\end{aligned}
\end{equation*}
where the three independently stated limits are
\begin{equation*}
(1-R_j^{-3})^{-2}\to1,
\qquad A_j\to|\Sigma|_g,
\qquad D_j\to0.
\end{equation*}
The display combines the exact mass scaling with the geometric area and flow limits.

\end{remark}

\backmatter
\pagestyle{headings}
\renewcommand{\chaptermark}[1]{\markboth{References}{}}
\section*{Acknowledgments}
This research was supported in part by the National Natural Science Foundation of China (NSFC) (Grant No. 12461007) and by the Key Project of Jiangxi Provincial Natural Science Foundation (Grant No. 20252BAC250003). It was also supported by the Project of Jiangxi Provincial Natural Science Foundation (Grant No. 20262BAC240205).

\section*{Data availability}
Data sharing is not applicable to this article as no datasets were generated or analysed during the current study.


\begin{thebibliography}{999}
\label{chap:references}
\setlength{\itemsep}{0.35em}
\raggedright
\bibitem{ch11:AbolarinwaSalawuOnate2019}
A. Abolarinwa, S. O. Salawu, and C. A. Onate, Gradient estimates for a nonlinear elliptic equation on smooth metric measure spaces and applications, Heliyon \textbf{5} (2019), no. 11, e02784. \DOI{10.1016/j.heliyon.2019.e02784}

\bibitem{ch15:Adams1975}
Adams R A. Sobolev Spaces. New York: Academic Press, 1975.

\bibitem{ch01:AY}
Adimurthi and S. L. Yadava, \emph{Positive solution for Neumann problem with critical non-linearity on boundary}, Comm. Partial Differential Equations \textbf{16} (1991),
1733--1760.
\DOI{10.1080/03605309108820821}.

\bibitem{ch01:APY}
Adimurthi, F. Pacella and S. L. Yadava, \emph{Interaction between the
geometry of the boundary and positive solutions of a semilinear
Neumann problem with critical nonlinearity}, J. Funct. Anal.
\textbf{113} (1993), 318--350.
\DOI{10.1006/jfan.1993.1053}.

\bibitem{ch01:AMY}
Adimurthi, G. Mancini and S. L. Yadava, \emph{The role of the mean
curvature in semilinear Neumann problem involving critical exponent},
Comm. Partial Differential Equations \textbf{20} (1995), no. 3--4, 591--631.
\DOI{10.1080/03605309508821110}.

\bibitem{ch05:AgostinianiMazzieri2020}
V. Agostiniani and L. Mazzieri, Monotonicity formulas in potential theory, \emph{Calc. Var. Partial Differential Equations} {\bf 59} (2020), no. 1, Article 6, 32 pp. \DOI{10.1007/s00526-019-1665-2}.

\bibitem{ch05:AgostinianiMazzieriOronzio2024}
V. Agostiniani, L. Mazzieri and F. Oronzio, A Green's function proof of the positive mass theorem, \emph{Comm. Math. Phys.} {\bf 405} (2024), no. 2, Paper No. 54, 23 pp. \DOI{10.1007/s00220-024-04941-8}.

\bibitem{ch05:AgostinianiPenrose2022}
V. Agostiniani, C. Mantegazza, L. Mazzieri and F. Oronzio, Riemannian Penrose inequality via nonlinear potential theory, \emph{Ann. Sc. Norm. Super. Pisa Cl. Sci.} {\bf 27} (2025), 27 pp. \DOI{10.2422/2036-2145.202409\_028}. \arXiv{2205.11642}v3 (2025).

\bibitem{ch16:AKM2026}
Agostiniani V, Karapiperi C, Mazzieri L. Riemannian Penrose Inequality for Manifolds with Corners via Non-Linear Potential Theory. arXiv:2606.27155, 2026.
\DOI{10.48550/arxiv.2606.27155}.

\bibitem{ch08:AiexMcCurdyMinter2024}
N. S. Aiex, S. McCurdy, and P. Minter. Quantitative Estimates on the Singular Set of Minimal Hypersurfaces with Bounded Index. \emph{Journal of Geometric Analysis} 34 (2024), Article 372. \DOI{10.1007/s12220-024-01822-3}; \href{https://arxiv.org/abs/2209.11992}{arXiv:2209.11992}.

\bibitem{ch15:Aiex2026}
Aiex N, McCurdy S, Minter P. Quantitative estimates on the topology and singular set of prescribed mean curvature hypersurfaces. arXiv:2602.19804, 2026.
\DOI{10.48550/arxiv.2602.19804}.

\bibitem{ch06:AliasBessaDajczer2009}
Al\'ias L J, Bessa G P, Dajczer M. The mean curvature of cylindrically bounded submanifolds. Math. Ann., 2009, {\bf 345}(2): 367--376. arXiv:0812.0623v2, 2009.
\DOI{10.1007/s00208-009-0357-1}.

\bibitem{ch08:Allard1972}
W. K. Allard. On the first variation of a varifold. \emph{Annals of Mathematics} (2) 95 (1972), no. 3, 417--491. \DOI{10.2307/1970868}.

\bibitem{ch10:AllardAlmgren1981}
W.~K. Allard and F.~J. Almgren, Jr.
\newblock On the radial behavior of minimal surfaces and the uniqueness of their tangent cones.
\newblock Ann. of Math. (2) 113(2):215--265, 1981.
\newblock \DOI{10.2307/2006984}.

\bibitem{ch10:Allard2024corrections}
W.~K. Allard.
\newblock Corrections to a paper of Allard and Almgren on the uniqueness of tangent cones.
\newblock arXiv:2407.06344, 2024.
\DOI{10.48550/arxiv.2407.06344}.

\bibitem{ch16:Allen2018}
Allen B. Inverse mean curvature flow and the stability of the positive mass theorem and Riemannian Penrose inequality under $L^2$ metric convergence. Annales Henri Poincar\'e, 2018, {\bf 19}(4): 1283--1306.
\DOI{10.1007/s00023-017-0641-7}.

\bibitem{ch08:Almgren1966}
F. J. Almgren Jr. Some interior regularity theorems for minimal surfaces and an extension of Bernstein's theorem. \emph{Annals of Mathematics} (2) 84 (1966), no. 2, 277--292. \DOI{10.2307/1970520}.

\bibitem{ch05:AntonelliXu2024}
G. Antonelli and K. Xu, New spectral Bishop--Gromov and Bonnet--Myers theorems and applications to isoperimetry, \arXiv{2405.08918}v4 (2026); to appear in \emph{J. Eur. Math. Soc.}
\DOI{10.48550/arxiv.2405.08918}.

\bibitem{ch06:AryanMcWeeney2026}
Aryan S, McWeeney A D. On the Calabi--Yau conjectures for minimal hypersurfaces in higher dimensions. arXiv:2602.16048v3, 2026.
\DOI{10.48550/arxiv.2602.16048}.

\bibitem{ch06:AryanMcWeeneyTinaglia2026}
Aryan S, McWeeney A D, Tinaglia G. Calabi--Yau conjecture for minimal hypersurfaces in $\mathbb{R}^4$ with bounded geometry. arXiv:2608.04364v2, 2026.
\DOI{10.48550/arxiv.2608.04364}.

\bibitem{ch02:Aubin1976}
T.~Aubin,
\emph{\'Equations diff\'erentielles non lin\'eaires et probl\`eme de Yamabe concernant la courbure scalaire},
J. Math. Pures Appl. (9) \textbf{55} (1976), no.~3, 269--296.

\bibitem{ch03:Aubin76}
T.~Aubin,
\emph{Probl\`emes isop\'erim\'etriques et espaces de Sobolev},
J.~Differential Geom. \textbf{11} (1976), 573--598.
\DOI{10.4310/jdg/1214433725}.

\bibitem{ch02:AubinBook1998}
T.~Aubin,
\emph{Some Nonlinear Problems in Riemannian Geometry},
Springer Monographs in Mathematics, Springer-Verlag, Berlin, 1998.
\DOI{10.1007/978-3-662-13006-3}.

\bibitem{ch15:Azagra2007}
Azagra D, Ferrera J, L\'opez-Mesas F, Rangel Y. Smooth approximation of Lipschitz functions on Riemannian manifolds. J. Math. Anal. Appl., 2007, {\bf 326}: 1370--1378.
\DOI{10.1016/j.jmaa.2006.03.088}.

\bibitem{ch04:BahriCoron1988}
A. Bahri and J.-M. Coron, On a nonlinear elliptic equation involving the critical Sobolev exponent: the effect of the topology of the domain, \emph{Comm. Pure Appl. Math.} {\bf 41} (1988), no. 3, 253--294. \DOI{10.1002/cpa.3160410302}.

\bibitem{ch11:BakryEmery1985}
D. Bakry and M. \'Emery, Diffusions hypercontractives, in: S\'eminaire de Probabilit\'es de Strasbourg, Lecture Notes in Mathematics \textbf{1123}, Springer, Berlin, 1985, 177--206. \DOI{10.1007/BFb0075847}

\bibitem{ch11:BakryGentilLedoux2014}
D. Bakry, I. Gentil, and M. Ledoux, Analysis and Geometry of Markov Diffusion Operators, Grundlehren der mathematischen Wissenschaften \textbf{348}, Springer, Cham, 2014. \DOI{10.1007/978-3-319-00227-9}

\bibitem{ch12:BallmannRiccatiNotes}
Ballmann W. Riccati equation and volume estimates. Lecture notes, Max Planck Institute for Mathematics, 2016. \url{https://people.mpim-bonn.mpg.de/hwbllmnn/archiv/Volume160309.pdf}.

\bibitem{ch15:Bartnik1986}
Bartnik R. The mass of an asymptotically flat manifold. Communications on Pure and Applied Mathematics, 1986, {\bf 39}(5): 661--693.
\DOI{10.1002/cpa.3160390505}.

\bibitem{ch08:BatistaMirandolaVitorio2017}
M. Batista, H. Mirandola, and F. Vitório. Hardy and Rellich inequalities for submanifolds in Hadamard spaces. \emph{Journal of Differential Equations} 263 (2017), 5813--5829. \DOI{10.1016/j.jde.2017.07.003}; \href{https://arxiv.org/abs/1611.04656}{arXiv:1611.04656}.

\bibitem{ch10:BK2017}
S. Becker-Kahn.
\newblock Transverse singularities of minimal two-valued graphs in arbitrary codimension.
\newblock J. Differential Geom. 107(2):241--325, 2017.
\newblock \DOI{10.4310/jdg/1506650421}.

\bibitem{ch10:BK2025}
S. Becker-Kahn, P. Minter, and N. Wickramasekera.
\newblock On the nature of stationary integral varifolds near multiplicity 2 planes.
\newblock arXiv:2507.13148, 2025.
\DOI{10.48550/arxiv.2507.13148}.

\bibitem{ch12:BellettiniTian2019}
Bellettini C, Tian G. Compactness results for triholomorphic maps. J. Eur. Math. Soc. (JEMS), 2019, {\bf 21}(5): 1271--1317. \DOI{10.4171/JEMS/860}.

\bibitem{ch06:BellettiniChodoshWickramasekera2019}
Bellettini C, Chodosh O, Wickramasekera N. Curvature estimates and sheeting theorems for weakly stable CMC hypersurfaces. Adv. Math., 2019, {\bf 352}: 133--157. \DOI{10.1016/j.aim.2019.05.023}.

\bibitem{ch10:Bellettini2025}
C. Bellettini.
\newblock Extensions of Schoen--Simon--Yau and Schoen--Simon theorems via iteration \`a la De Giorgi.
\newblock Invent. Math. 240(1):1--34, 2025.
\newblock \DOI{10.1007/s00222-025-01317-0}.

\bibitem{ch07:BellettiniMarshallStevens2025}
C. Bellettini and K. Marshall-Stevens, On isolated singularities and generic regularity of min--max CMC hypersurfaces, \emph{J. Geom. Anal.} {\bf 35} (2025), no. 4, Article 126. \DOI{10.1007/s12220-025-01956-y}.

\bibitem{ch10:BLPS2026}
C. Bellettini, M. M.-c. Li, D. Parise, and L. Sarnataro.
\newblock Regularity and compactness theory of stable free-boundary minimal hypersurfaces.
\newblock arXiv:2610.09596v1, 2026.
\DOI{10.48550/arxiv.2610.09596}.

\bibitem{ch16:BFM2025}
Benatti L, Fogagnolo M, Mazzieri L. On the isoperimetric Riemannian Penrose inequality. Communications on Pure and Applied Mathematics, 2025, {\bf 78}(5): 1042--1085.
\DOI{10.1002/cpa.22239}.

\bibitem{ch16:BenattiFogagnolo2026}
Benatti L, Fogagnolo M. An isoperimetric characterization of a new ADM-like mass for $C^0$-asymptotically flat manifolds. arXiv:2608.27103, 2026.
\DOI{10.48550/arxiv.2608.27103}.

\bibitem{ch04:BenguriaBenguria2017}
R. D. Benguria and S. Benguria, The Brezis--Nirenberg problem for the Laplacian with a singular drift in $\mathbb{R}^n$ and $\mathbb{S}^n$, \emph{Nonlinear Anal.} {\bf 157} (2017), 189--211. \DOI{10.1016/j.na.2017.03.006}.

\bibitem{ch06:BergerDallAraSon2020}
Berger F, Dall\'Ara G M, Son D N. Exponential decay of Bergman kernels on complete Hermitian manifolds with Ricci curvature bounded from below. Complex Var. Elliptic Equ., 2020, {\bf 65}(12): 2086--2111. \DOI{10.1080/17476933.2019.1691173}.

\bibitem{ch08:Bernstein1915}
S. N. Bernstein. Sur un théorème de géométrie et ses applications aux équations aux dérivées partielles du type elliptique. \emph{Comm. Soc. Math. Kharkov} (2) 15 (1915--1917), 38--45.

\bibitem{ch16:Bi2026}
Bi Y, Hao T, He S, Shi Y, Zhu J. A proof for the Riemannian positive mass theorem up to dimension 19. arXiv:2603.02769v2, 2026.
\DOI{10.48550/arxiv.2603.02769}.

\bibitem{ch16:BiMassCapacity2026}
Bi Y. Mass-capacity rigidity for asymptotically flat manifolds with arbitrary ends. arXiv:2609.08579v1, 2026.
\DOI{10.48550/arxiv.2609.08579}.

\bibitem{ch16:BiZhu2026}
Bi Y, Zhu J. Riemannian Penrose inequality in all dimensions. arXiv:2605.00680v2, 2026.
\DOI{10.48550/arxiv.2605.00680}.

\bibitem{ch03:BianchiEgnell91}
G.~Bianchi, H.~Egnell,
\emph{A note on the Sobolev inequality},
J.~Funct. Anal. \textbf{100} (1991), no.~1, 18--24.
\DOI{10.1016/0022-1236(91)90099-q}.

\bibitem{ch11:Bochner1948}
S. Bochner, Curvature and Betti numbers, Annals of Mathematics \textbf{49} (1948), no. 2, 379--390. \DOI{10.2307/1969287}

\bibitem{ch08:BombieriDeGiorgiGiusti1969}
E. Bombieri, E. De Giorgi, and E. Giusti. Minimal cones and the Bernstein problem. \emph{Inventiones Mathematicae} 7 (1969), no. 3, 243--268. \DOI{10.1007/BF01404309}.

\bibitem{ch04:BonheureCasterasPremoselli2024}
D. Bonheure, J.-B. Casteras and B. Premoselli, Classification of radial blow-up at the first critical exponent for the Lin--Ni--Takagi problem in the ball, \emph{Math. Ann.} {\bf 390} (2024), no. 4, 5553--5605. \DOI{10.1007/s00208-024-02888-8}.

\bibitem{ch05:Bray1997}
H. L. Bray, The Penrose inequality in general relativity and volume comparison theorems involving scalar curvature, PhD Thesis, Stanford University, 1997. \arXiv{0902.3241} (2009).
\DOI{10.48550/arxiv.0902.3241}.

\bibitem{ch05:Bray2001}
H. L. Bray, Proof of the Riemannian Penrose inequality using the positive mass theorem, \emph{J. Differential Geom.} {\bf 59} (2001), no. 2, 177--267. \DOI{10.4310/jdg/1090349428}. \arXiv{math/9911173} (1999).

\bibitem{ch16:BrayIga2002}
Bray H L, Iga K. Superharmonic functions in $R^n$ and the Penrose inequality in general relativity. Communications in Analysis and Geometry, 2002, {\bf 10}(5): 999--1016.
\DOI{10.4310/cag.2002.v10.n5.a5}.

\bibitem{ch16:BrayChrusciel2004}
Bray H L, Chru\'sciel P T. The Penrose inequality. The Einstein Equations and the Large Scale Behavior of Gravitational Fields. Basel: Birkh\"auser, 2004: 39--70.
\DOI{10.1007/978-3-0348-7953-8_2}.

\bibitem{ch16:BrayMiao2008}
Bray H L, Miao P. On the capacity of surfaces in manifolds with nonnegative scalar curvature. Inventiones Mathematicae, 2008, {\bf 172}(3): 459--475.
\DOI{10.1007/s00222-007-0102-x}.

\bibitem{ch05:BrayLee2009}
H. L. Bray and D. A. Lee, On the Riemannian Penrose inequality in dimensions less than eight, \emph{Duke Math. J.} {\bf 148} (2009), no. 1, 81--106. \DOI{10.1215/00127094-2009-020}. \arXiv{0705.1128} (2007).

\bibitem{ch16:BrayKhuri2010}
Bray H L, Khuri M A. A Jang equation approach to the Penrose inequality. Discrete and Continuous Dynamical Systems, 2010, {\bf 27}(2): 741--766.
\DOI{10.3934/dcds.2010.27.741}.

\bibitem{ch16:BKKS22}
Bray H L, Kazaras D P, Khuri M A, Stern D L. Harmonic functions and the mass of 3-dimensional asymptotically flat Riemannian manifolds. J. Geom. Anal., 2022, {\bf 32}(6): Paper No. 184, 29 pp.
\DOI{10.1007/s12220-022-00924-0}.

\bibitem{ch15:BHKKZ23}
Bray H, Hirsch S, Kazaras D, Khuri M, Zhang Y. Spacetime harmonic functions and applications to mass. Perspectives in Scalar Curvature. Vol. 2. Hackensack: World Scientific, 2023: 593--639.
\DOI{10.1142/9789811273230_0017}.

\bibitem{ch04:Brendle2008}
S. Brendle, Blow-up phenomena for the Yamabe equation, \emph{J. Amer. Math. Soc.} {\bf 21} (2008), no. 4, 951--979. \DOI{10.1090/S0894-0347-07-00575-9}.

\bibitem{ch04:BrendleMarques2009}
S. Brendle and F. C. Marques, Blow-up phenomena for the Yamabe equation II, \emph{J. Differential Geom.} {\bf 81} (2009), no. 2, 225--250. \DOI{10.4310/jdg/1231856261}.

\bibitem{ch07:Brendle2021}
S. Brendle, The isoperimetric inequality for a minimal submanifold in Euclidean space, \emph{J. Amer. Math. Soc.} {\bf 34} (2021), no. 2, 595--603. \DOI{10.1090/jams/969}. \arXiv{1907.09446}v4 (2020).

\bibitem{ch15:Brendle2025}
Brendle S, Hung P K. The rigidity statement in the Horowitz-Myers conjecture. arXiv:2504.16812, 2025.
\DOI{10.48550/arxiv.2504.16812}.

\bibitem{ch15:Brendle2026}
Brendle S, Wang Y. A dimension descent scheme for the positive mass theorem in arbitrary dimension. arXiv:2604.08473, 2026.
\DOI{10.48550/arxiv.2604.08473}.

\bibitem{ch16:BrendleWang2026}
Brendle S, Wang Y. On the spacetime positive energy theorem in arbitrary dimension. arXiv:2604.18561v2, 2026.
\DOI{10.48550/arxiv.2604.18561}.

\bibitem{ch04:BrezisLieb1983}
H. Br\'ezis and E. H. Lieb, A relation between pointwise convergence of functions and convergence of functionals, \emph{Proc. Amer. Math. Soc.} {\bf 88} (1983), no. 3, 486--490. \DOI{10.1090/S0002-9939-1983-0699419-3}.

\bibitem{ch04:BrezisNirenberg1983}
H. Br\'ezis and L. Nirenberg, Positive solutions of nonlinear elliptic equations involving critical Sobolev exponents, \emph{Comm. Pure Appl. Math.} {\bf 36} (1983), no. 4, 437--477. \DOI{10.1002/cpa.3160360405}.

\bibitem{ch11:Brighton2013}
K. Brighton, A Liouville-type theorem for smooth metric measure spaces, Journal of Geometric Analysis \textbf{23} (2013), no. 2, 562--570. \DOI{10.1007/s12220-011-9253-5}; \href{https://arxiv.org/abs/1006.0751v2}{arXiv:1006.0751v2}

\bibitem{ch16:BurkhardtGuim2026}
Burkhardt-Guim P. A continuous positive mass theorem for perturbations of Euclidean space. arXiv:\allowbreak 2609.25550, 2026.
\DOI{10.48550/arxiv.2609.25550}.

\bibitem{ch06:CabreMiraglio2022}
Cabr\'e X, Miraglio P. Universal Hardy--Sobolev inequalities on hypersurfaces of Euclidean space. Commun. Contemp. Math., 2022, {\bf 24}(5): Paper No. 2150063, 25 pp. \DOI{10.1142/S0219199721500632}.

\bibitem{ch05:CabreGreen2026}
X. Cabr\'e, G. Catino, L. Mari, P. Mastrolia and A. Roncoroni, Gradient estimates for the Green kernel under spectral Ricci bounds, and the stable Bernstein theorem in $\mathbb R^4$, \arXiv{2604.14393}v1 (2026).
\DOI{10.1090/tran/9928}.

\bibitem{ch02:CKN1984}
L.~Caffarelli, R.~Kohn, and L.~Nirenberg,
\emph{First order interpolation inequalities with weights},
Compositio Math. \textbf{53} (1984), no.~3, 259--275.

\bibitem{ch04:CaffarelliGidasSpruck1989}
L. A. Caffarelli, B. Gidas and J. Spruck, Asymptotic symmetry and local behavior of semilinear elliptic equations with critical Sobolev growth, \emph{Comm. Pure Appl. Math.} {\bf 42} (1989), no. 3, 271--297. \DOI{10.1002/cpa.3160420304}.

\bibitem{ch12:CaniatoRiviere2023}
Caniato R, Rivi\`ere T. The unique tangent cone property for weakly holomorphic maps into projective algebraic varieties. Duke Math. J., 2023, {\bf 172}(13): 2471--2536. \DOI{10.1215/00127094-2022-0087}.

\bibitem{ch13:CaniatoParise2025}
Caniato R, Parise D. Symmetric log-epiperimetric inequality for harmonic maps with analytic target and applications. arXiv:2505.08152v1, 2025.
\DOI{10.48550/arxiv.2505.08152}.

\bibitem{ch16:BrillCantor1981}
Cantor M, Brill D. The Laplacian on asymptotically flat manifolds and the specification of scalar curvature. Compositio Mathematica, 1981, {\bf 43}(3): 317--330.

\bibitem{ch05:CaoShenZhu1997}
H.-D. Cao, Y. Shen and S. Zhu, The structure of stable minimal hypersurfaces in $\mathbb{R}^{n+1}$, \emph{Math. Res. Lett.} {\bf 4} (1997), no. 5, 637--644. \DOI{10.4310/MRL.1997.v4.n5.a2}. \arXiv{dg-ga/9709001} (1997).

\bibitem{ch01:CNY}
D. Cao, E. S. Noussair and S. Yan, \emph{Existence and nonexistence of
interior-peaked solution for a nonlinear Neumann problem}, Pacific J.
Math. \textbf{200} (2001), 19--42.
\DOI{10.2140/pjm.2001.200.19}.

\bibitem{ch04:CaoPeng2003}
D. Cao and S. Peng, A global compactness result for singular elliptic problems
involving critical Sobolev exponent, \emph{Proc. Amer. Math. Soc.}
{\bf 131} (2003), no. 6, 1857--1866.
\DOI{10.1090/S0002-9939-02-06729-1}.

\bibitem{ch11:Cao2010}
H. D. Cao, Recent progress on Ricci solitons, in: Recent Advances in Geometric Analysis, Advanced Lectures in Mathematics \textbf{11}, International Press, Somerville, MA, 2010, 1--38. \href{https://arxiv.org/abs/0908.2006v1}{arXiv:0908.2006v1}
\DOI{10.48550/arxiv.0908.2006}.

\bibitem{ch07:CarlottoLiWang2025}
A. Carlotto, Y. Li and Z. Wang, Non-persistence of strongly isolated singularities, and geometric applications, \DOI{10.48550/arXiv.2411.12677}. \arXiv{2411.12677}v2 (2025).

\bibitem{ch06:Carron2007}
G. Carron. In\'egalit\'es de Hardy sur les vari\'et\'es riemanniennes non-compactes. J. Math. Pures Appl. (9), 1997, {\bf 76}(10): 883--891. \DOI{10.1016/S0021-7824(97)89976-X}.

\bibitem{ch10:CatinoMastroliaRoncoroni2024}
G. Catino, P. Mastrolia, and A. Roncoroni.
\newblock Two rigidity results for stable minimal hypersurfaces.
\newblock Geom. Funct. Anal. 34(1):1--18, 2024.
\newblock \DOI{10.1007/s00039-024-00662-1}.

\bibitem{ch02:CatrinaWang2001}
F.~Catrina and Z.-Q.~Wang,
\emph{On the Caffarelli--Kohn--Nirenberg inequalities: sharp
constants, existence (and nonexistence), and symmetry of extremal
functions},
Comm. Pure Appl. Math. \textbf{54} (2001), no.~2, 229--258.
\DOI{10.1002/1097-0312(200102)54:2<229::aid-cpa4>3.0.co;2-i}.

\bibitem{ch15:CecchiniLesourdZeidler2024}
Cecchini S, Lesourd M, Zeidler R. Positive mass theorems for spin initial data sets with arbitrary ends and dominant energy shields. International Mathematics Research Notices, 2024, {\bf 2024}(9): 7870--7890.
\DOI{10.1093/imrn/rnad315}.

\bibitem{ch15:CecchiniZeidler2024}
Cecchini S, Zeidler R. The positive mass theorem and distance estimates in the spin setting. Transactions of the American Mathematical Society, 2024, {\bf 377}(8): 5271--5288.
\DOI{10.1090/tran/8942}.

\bibitem{ch12:ChangChenWei2016}
Chang S-C, Chen J-T, Wei S W. Liouville properties for $p$-harmonic maps with finite $q$-energy. Trans. Amer. Math. Soc., 2016, {\bf 368}(2): 787--825. \DOI{10.1090/tran/6351}.

\bibitem{ch11:CharalambousLuRowlett2015}
N. Charalambous, Z. Lu, and J. Rowlett, Eigenvalue estimates on Bakry--\'Emery manifolds, in: Elliptic and Parabolic Equations, Springer Proceedings in Mathematics \& Statistics \textbf{119}, Springer, Cham, 2015, 45--61. \DOI{10.1007/978-3-319-12547-3_2}; \href{https://arxiv.org/abs/2012.06489v1}{arXiv:2012.06489v1}

\bibitem{ch14:Chavel1984}
Chavel I. \textit{Eigenvalues in Riemannian Geometry}. Pure and Applied Mathematics 115, Academic Press, Orlando, FL, 1984, pp. xiv+362. Including a chapter by Burton Randol and an appendix by Jozef Dodziuk. ISBN 0-12-170640-0.
\DOI{10.1016/s0079-8169(08)x6051-9}.

\bibitem{ch12:CheegerGromoll1971}
Cheeger J, Gromoll D. The splitting theorem for manifolds of nonnegative Ricci curvature. J. Differential Geom., 1971, {\bf 6}(1): 119--128. \DOI{10.4310/jdg/1214430220}.

\bibitem{ch11:Cheeger1997}
J. Cheeger and T. H. Colding, On the structure of spaces with Ricci curvature bounded below. I, Journal of Differential Geometry \textbf{46} (1997), no. 3, 406--480. \DOI{10.4310/jdg/1214459974}

\bibitem{ch12:CheegerNaberHarmonic2013}
Cheeger J, Naber A. Quantitative stratification and the regularity of harmonic maps and minimal currents. Comm. Pure Appl. Math., 2013, {\bf 66}(6): 965--990. \DOI{10.1002/cpa.21446}.

\bibitem{ch12:CheegerNaberValtorta2015}
Cheeger J, Naber A, Valtorta D. Critical sets of elliptic equations. Comm. Pure Appl. Math., 2015, {\bf 68}(2): 173--209. \DOI{10.1002/cpa.21518}.

\bibitem{ch02:CheikhAli2026}
H.~Cheikh Ali,
\emph{Boundary blow-up estimates for critical elliptic equations
with a Hardy--Sobolev singularity},
Anal. PDE \textbf{19} (2026), to appear.

\bibitem{ch06:ChenXu2025}
Q. Chen, X.W. Xu. Stable minimal hypersurfaces in Euclidean space. Sci. Sin. Math., 2025, {\bf 55}(1): 107--130. \DOI{10.1360/SSM-2024-0064}.

\bibitem{ch11:ChengYau1975}
S. Y. Cheng and S.-T. Yau, Differential equations on Riemannian manifolds and their geometric applications, Communications on Pure and Applied Mathematics \textbf{28} (1975), no. 3, 333--354. \DOI{10.1002/cpa.3160280303}

\bibitem{ch01:C}
P. Cherrier, \emph{Probl\`emes de Neumann non lin\'eaires sur les
vari\'et\'es riemanniennes}, J. Funct. Anal. \textbf{57} (1984),
154--206.
\DOI{10.1016/0022-1236(84)90094-6}.

\bibitem{ch07:ChodoshKetoverMaximo2017}
O. Chodosh, D. Ketover and D. Maximo, Minimal hypersurfaces with bounded index, \emph{Invent. Math.} {\bf 209} (2017), no. 3, 617--664. \DOI{10.1007/s00222-017-0717-5}. \arXiv{1509.06724}v4 (2017).

\bibitem{ch10:ChodoshLiokumovichSpolaor2022}
O. Chodosh, Y. Liokumovich, and L. Spolaor.
\newblock Singular behavior and generic regularity of min-max minimal hypersurfaces.
\newblock Ars Inven. Anal. 2022, Paper No. 2, 27 pp.
\newblock \DOI{10.15781/j4aj-kd66}.
\newblock arXiv:2007.11560.

\bibitem{ch05:ChodoshLi2023}
O. Chodosh and C. Li, Stable anisotropic minimal hypersurfaces in $\mathbb{R}^{4}$, \emph{Forum Math. Pi} {\bf 11} (2023), Paper e3, 22 pp. \DOI{10.1017/fmp.2023.1}. \arXiv{2206.06394} (2022).

\bibitem{ch05:ChodoshLiSoap2024}
O. Chodosh and C. Li, Generalized soap bubbles and the topology of manifolds with positive scalar curvature, \emph{Ann. of Math. (2)} {\bf 199} (2024), no. 2, 707--740. \DOI{10.4007/annals.2024.199.2.3}.

\bibitem{ch15:CMS24}
Chodosh O, Mantoulidis C, Schulze F. Improved generic regularity of codimension-1 minimizing integral currents. Ars Inveniendi Analytica, 2024: Paper No. 3, 16 pp.
\DOI{10.15781/z70n-ed29}.

\bibitem{ch10:ChodoshLi2024}
O. Chodosh and C. Li.
\newblock Stable minimal hypersurfaces in $\mathbb R^4$.
\newblock Acta Math. 233(1):1--31, 2024.
\newblock \DOI{10.4310/ACTA.2024.v233.n1.a1}.

\bibitem{ch15:Chodosh2025}
Chodosh O, Mantoulidis C, Schulze F, Wang Z. Generic regularity for minimizing hypersurfaces in dimension 11. arXiv:2506.12852, 2025.
\DOI{10.48550/arxiv.2506.12852}.

\bibitem{ch06:ChodoshLiStrykerJEMS2026}
Chodosh O, Li C, Stryker D. Complete stable minimal hypersurfaces in positively curved 4-manifolds. J. Eur. Math. Soc. (JEMS), 2026, {\bf 28}(4): 1457--1487. \DOI{10.4171/JEMS/1499}.

\bibitem{ch07:ChodoshMantoulidisSchulze2023}
O. Chodosh, C. Mantoulidis and F. Schulze, Generic regularity for minimizing hypersurfaces in dimensions 9 and 10, \emph{Publ. Math. Inst. Hautes \'Etudes Sci.} {\bf 143} (2026), 143--188. \DOI{10.5802/pmihes.25}. \arXiv{2302.02253}v3 (2026).

\bibitem{ch10:ChodoshLiMinterStryker2024}
O. Chodosh, C. Li, P. Minter, and D. Stryker.
\newblock Stable minimal hypersurfaces in $\mathbb R^5$.
\newblock Ann. of Math. (2) 204(1):423--453, 2026.
\newblock \DOI{10.4007/annals.2026.204.1.5}.

\bibitem{ch12:Choi1982}
Choi H I. On the Liouville theorem for harmonic maps. Proc. Amer. Math. Soc., 1982, {\bf 85}(1): 91--94. \DOI{10.1090/S0002-9939-1982-0647905-3}.

\bibitem{ch02:ChouChu1993}
K.~S.~Chou and C.~W.~Chu,
\emph{On the best constant for a weighted Sobolev--Hardy inequality},
J. London Math. Soc. (2) \textbf{48} (1993), no.~1, 137--151.
\DOI{10.1112/jlms/s2-48.1.137}.

\bibitem{ch15:ChuLeeWan2026}
Chu J, Lee M-C, Wan J. Rigidity of positive mass theorem with fast metric decay. arXiv:2607.17236, 2026.
\DOI{10.48550/arxiv.2607.17236}.

\bibitem{ch04:CianchiFuscoMaggiPratelli2009}
A. Cianchi, N. Fusco, F. Maggi and A. Pratelli, The sharp Sobolev inequality in quantitative form, \emph{J. Eur. Math. Soc. (JEMS)} {\bf 11} (2009), no. 5, 1105--1139.
\DOI{10.4171/jems/176}.

\bibitem{ch03:CPP25}
G.~Ciraolo, F.~Pacella, C.~C.~Polvara,
\emph{Stability for the Sobolev inequality in cones},
J. Differential Equations \textbf{433} (2025), 113325.
\DOI{10.1016/j.jde.2025.113325};
\href{https://arxiv.org/abs/2502.11087}{arXiv:2502.11087}.

\bibitem{ch16:Colding1997}
Colding T H, Minicozzi W P II. Harmonic functions on manifolds. Annals of Mathematics, 1997, {\bf 146}(3): 725--747.
\DOI{10.2307/2952459}.

\bibitem{ch05:ColdingMinicozzi2008CY}
T. H. Colding and W. P. Minicozzi II, The Calabi--Yau conjectures for embedded surfaces, \emph{Ann. of Math. (2)} {\bf 167} (2008), no. 1, 211--243. \DOI{10.4007/annals.2008.167.211}.

\bibitem{ch05:ColdingMinicozzi2011}
T. H. Colding and W. P. Minicozzi II, \emph{A Course in Minimal Surfaces}, Grad. Stud. Math. 121, Amer. Math. Soc., Providence, RI, 2011, xii+313 pp. \DOI{10.1090/gsm/121}. ISBN 978-0-8218-5323-8.

\bibitem{ch07:ColomboEdelenSpolaor2022}
M. Colombo, N. Edelen and L. Spolaor, The singular set of minimal surfaces near polyhedral cones, \emph{J. Differential Geom.} {\bf 120} (2022), no. 3, 411--503. \DOI{10.4310/jdg/1649953512}. \arXiv{1709.09957} (2017).

\bibitem{ch13:DaiWangWang2026}
Dai Z, Wang H, Wang W. $W^{2,1}$ estimate for stationary harmonic maps. arXiv:2612.14977v1, 2026.
\DOI{10.48550/arxiv.2612.14977}.

\bibitem{ch06:DAmbrosioDipierro2014}
D\'Ambrosio L, Dipierro S. Hardy inequalities on Riemannian manifolds and applications. Ann. Inst. H. Poincar\'e C Anal. Non Lin\'eaire, 2014, {\bf 31}(3): 449--475. \DOI{10.1016/j.anihpc.2013.04.004}.

\bibitem{ch07:Davini2004}
A. Davini, On calibrations for Lawson's cones, \emph{Rend. Sem. Mat. Univ. Padova} {\bf 111} (2004), 55--70. \href{https://www.numdam.org/item/RSMUP_2004__111__55_0.pdf}{Numdam full text}.

\bibitem{ch06:Giorgi1960}
De Giorgi, E,  Frontiere orientate di misura minima. Sem. Mat. Sc. Norm. Sup. Pisa, A.A. 1960/61.

\bibitem{ch07:DeGiorgi1965}
E. de Giorgi, Una estensione del teorema di Bernstein, \emph{Ann. Scuola Norm. Sup. Pisa Cl. Sci. (3)} {\bf 19} (1965), no. 1, 79--85. \href{https://numdam.org/item/ASNSP_1965_3_19_1_79_0.pdf}{Numdam full text}.

\bibitem{ch10:DeLellisSpadaro2011}
C. De~Lellis and E. Spadaro.
\newblock $Q$-valued functions revisited.
\newblock Mem. Amer. Math. Soc. 211(991), vi+79 pp., 2011.
\newblock \DOI{10.1090/S0065-9266-10-00607-1}.

\bibitem{ch07:DeLellisAllardNotes}
C. De Lellis, Allard's interior regularity theorem: an invitation to stationary varifolds, lecture notes, University of Z\"urich, 2012. \href{https://www.math.ias.edu/delellis/sites/math.ias.edu.delellis/files/allard_40.pdf}{Institute for Advanced Study full text}.

\bibitem{ch10:DLSGradient2014}
C. De~Lellis and E. Spadaro.
\newblock Regularity of area minimizing currents I: gradient $L^p$ estimates.
\newblock Geom. Funct. Anal. 24(6):1831--1884, 2014.
\newblock \DOI{10.1007/s00039-014-0306-3}.

\bibitem{ch10:DeLellisSpadaro2015}
C. De~Lellis and E. Spadaro.
\newblock Multiple valued functions and integral currents.
\newblock Ann. Sc. Norm. Super. Pisa Cl. Sci. (5) 14(4):1239--1269, 2015.
\newblock \DOI{10.2422/2036-2145.201306_002}.

\bibitem{ch10:DLSCenter2016}
C. De~Lellis and E. Spadaro.
\newblock Regularity of area minimizing currents II: center manifold.
\newblock Ann. of Math. (2) 183(2):499--575, 2016.
\newblock \DOI{10.4007/annals.2016.183.2.2}.

\bibitem{ch10:DLSBlowup2016}
C. De~Lellis and E. Spadaro.
\newblock Regularity of area minimizing currents III: blow-up.
\newblock Ann. of Math. (2) 183(2):577--617, 2016.
\newblock \DOI{10.4007/annals.2016.183.2.3}.

\bibitem{ch10:DeLellis2016}
C. De Lellis.
\newblock The size of the singular set of area-minimizing currents.
\newblock Surv. Differ. Geom. 21(1):1--83, 2016.
\newblock \DOI{10.4310/sdg.2016.v21.n1.a1}.

\bibitem{ch04:DengSunWei2025}
B. Deng, L. Sun and J. Wei, Sharp quantitative estimates of Struwe's decomposition, \emph{Duke Math. J.} {\bf 174} (2025), no. 1, 159--228. \DOI{10.1215/00127094-2024-0026}.

\bibitem{ch07:Dimler2025}
B. Dimler, Minimal submanifolds with multiple isolated singularities, \DOI{10.48550/arXiv.2409.20327}. \arXiv{2409.20327}v4 (2025).

\bibitem{ch07:Ding2020}
Q. Ding, Minimal cones and self-expanding solutions for mean curvature flows, \emph{Math. Ann.} {\bf 376} (2020), no. 1--2, 359--405. \DOI{10.1007/s00208-019-01941-1}. \arXiv{1503.02612}v4 (2022).

\bibitem{ch07:dCP1979}
M. P. do Carmo and C. K. Peng, Stable complete minimal surfaces in $\mathbb R^3$ are planes, \emph{Bull. Amer. Math. Soc. (N.S.)} {\bf 1} (1979), no. 6, 903--906. \DOI{10.1090/S0273-0979-1979-14689-5}.

\bibitem{ch03:DEFFL22}
J.~Dolbeault, M.~J.~Esteban, A.~Figalli, R.~L.~Frank, M.~Loss,
\emph{Sharp stability for Sobolev and log-Sobolev inequalities, with
optimal dimensional dependence},
Cambridge Journal of Mathematics \textbf{13} (2025), no.~2, 359--430.
\DOI{10.4310/cjm.250325022725};
\href{https://arxiv.org/abs/2209.08651}{arXiv:2209.08651}.

\bibitem{ch12:DongWei2011}
Dong Y, Wei S W. On vanishing theorems for vector bundle valued $p$-forms and their applications. Comm. Math. Phys., 2011, {\bf 304}(2): 329--368. \DOI{10.1007/s00220-011-1227-8}.

\bibitem{ch16:Dong2025}
Dong C. Stability for the 3D Riemannian Penrose inequality. Geometry \& Topology, 2025, {\bf 29}(9): 4911--4945.
\DOI{10.2140/gt.2025.29.4911}.

\bibitem{ch16:DS25}
Dong C, Song A. Stability of Euclidean 3-space for the positive mass theorem. Inventiones Mathematicae, 2025, {\bf 239}(1): 287--319.
\DOI{10.1007/s00222-024-01302-z}.

\bibitem{ch04:Druet2002}
O. Druet, Elliptic equations with critical Sobolev exponents in dimension 3, \emph{Ann. Inst. H. Poincar\'e Anal. Non Lin\'eaire} {\bf 19} (2002), no. 2, 125--142.
\DOI{10.1016/s0294-1449(02)00095-1}.

\bibitem{ch11:DungWu2021}
N. T. Dung and J.-Y. Wu, Gradient estimates for weighted harmonic function with Dirichlet boundary condition, Nonlinear Analysis \textbf{213} (2021), Article 112498. \DOI{10.1016/j.na.2021.112498}; \href{https://arxiv.org/abs/2105.06205v2}{arXiv:2105.06205v2}

\bibitem{ch07:EdelenSpolaor2023}
N. Edelen and L. Spolaor, Regularity of minimal surfaces near quadratic cones, \emph{Ann. of Math. (2)} {\bf 198} (2023), no. 3, 1013--1046. \DOI{10.4007/annals.2023.198.3.2}. \arXiv{1910.00441} (2019).

\bibitem{ch07:EdelenSzekelyhidi2024}
N. Edelen and G. Sz\'ekelyhidi, A Liouville-type theorem for cylindrical cones, \emph{Comm. Pure Appl. Math.} {\bf 77} (2024), no. 8, 3557--3580. \DOI{10.1002/cpa.22192}. \arXiv{2301.05967}v2 (2023).

\bibitem{ch07:Edelen2024}
N. Edelen, Degeneration of 7-dimensional minimal hypersurfaces which are stable or have a bounded index, \emph{Arch. Ration. Mech. Anal.} {\bf 248} (2024), no. 4, Paper No. 65, 73 pp. \DOI{10.1007/s00205-024-02003-w}.

\bibitem{ch07:EdelenSpolaorVelichkov2024}
N. Edelen, L. Spolaor and B. Velichkov, The symmetric (log-)epiperimetric inequality and a decay-growth estimate, \emph{Calc. Var. Partial Differential Equations} {\bf 63} (2024), no. 1, Paper No. 2, 29 pp. \DOI{10.1007/s00526-023-02610-7}. \arXiv{2304.11129} (2023).

\bibitem{ch12:EellsSampson1964}
Eells J, Sampson J H. Harmonic mappings of Riemannian manifolds. Amer. J. Math., 1964, {\bf 86}(1): 109--160. \DOI{10.2307/2373037}.

\bibitem{ch16:Eichmair2016}
Eichmair M, Huang L-H, Lee D A, Schoen R. The spacetime positive mass theorem in dimensions less than eight. Journal of the European Mathematical Society, 2016, {\bf 18}(1): 83--121.
\DOI{10.4171/jems/584}.

\bibitem{ch15:Eichmair2023}
Eichmair M, K\"{o}rber T. Schoen's conjecture for limits of isoperimetric surfaces. Journal of Differential Geometry, 2026, {\bf 133}(1): 15--59.
\DOI{10.4310/jdg/1777907262}.

\bibitem{ch07:EngelsteinSpolaorVelichkov2019}
M. Engelstein, L. Spolaor and B. Velichkov, (Log-)epiperimetric inequality and regularity over smooth cones for almost area-minimizing currents, \emph{Geom. Topol.} {\bf 23} (2019), no. 1, 513--540. \DOI{10.2140/gt.2019.23.513}. \arXiv{1802.00418} (2018).

\bibitem{ch02:Escobar1988}
J.~F.~Escobar,
\emph{Sharp constant in a Sobolev trace inequality},
Indiana Univ. Math. J. \textbf{37} (1988), no.~3, 687--698.
\DOI{10.1512/iumj.1988.37.37033}.

\bibitem{ch03:Escobar92}
J.~F.~Escobar,
\emph{Conformal deformation of a Riemannian metric to a scalar flat
metric with constant mean curvature on the boundary},
Ann. of Math. (2) \textbf{136} (1992), no.~1, 1--50.
\DOI{10.2307/2946545}.

\bibitem{ch13:Evans1991}
Evans L C. Partial regularity for stationary harmonic maps into spheres. Arch. Rational Mech. Anal., 1991, {\bf 116}(2): 101--113. \DOI{10.1007/BF00375587}.

\bibitem{ch03:EvansBook}
L.~C.~Evans,
\emph{Partial differential equations},
Second edition, Graduate Studies in Mathematics \textbf{19},
American Mathematical Society, Providence, RI, 2010.
\DOI{10.1090/gsm/019}.

\bibitem{ch10:EG2015}
L.~C. Evans and R.~F. Gariepy.
\newblock Measure theory and fine properties of functions.
\newblock Revised edition, xiv+299 pp., CRC Press, 2015.
\newblock \DOI{10.1201/b18333}.

\bibitem{ch02:FelliSchneider2003}
V.~Felli and M.~Schneider,
\emph{Perturbation results of critical elliptic equations of
Caffarelli--Kohn--Nirenberg type},
J. Differential Equations \textbf{191} (2003), no.~1, 121--142.
\DOI{10.1016/s0022-0396(02)00085-2}.

\bibitem{ch03:FigalliNeumayer18}
A.~Figalli, R.~Neumayer,
\emph{Gradient stability for the Sobolev inequality: the case
$p\ge2$},
J.~Eur. Math. Soc. \textbf{21} (2019), 319--354.
\DOI{10.4171/jems/837}.

\bibitem{ch03:FigalliGlaudo20}
A.~Figalli, F.~Glaudo,
\emph{On the sharp stability of critical points of the Sobolev
inequality},
Arch. Ration. Mech. Anal. \textbf{237} (2020), no.~1, 201--258.
\DOI{10.1007/s00205-020-01506-6}.

\bibitem{ch04:FigalliZhang2022}
A. Figalli and Y. R.-Y. Zhang, Sharp gradient stability for the Sobolev inequality, \emph{Duke Math. J.} {\bf 171} (2022), no. 12, 2407--2459.
\DOI{10.1215/00127094-2022-0051}.

\bibitem{ch12:FischerColbrie1980}
Fischer-Colbrie D. Some rigidity theorems for minimal submanifolds of the sphere. Acta Math., 1980, {\bf 145}(1--2): 29--46. \DOI{10.1007/BF02414184}.

\bibitem{ch07:FischerColbrieSchoen1980}
D. Fischer-Colbrie and R. Schoen, The structure of complete stable minimal surfaces in 3-manifolds of non-negative scalar curvature, \emph{Comm. Pure Appl. Math.} {\bf 33} (1980), no. 2, 199--211. \DOI{10.1002/cpa.3160330206}.

\bibitem{ch08:Fleming1962}
W. H. Fleming. On the oriented Plateau problem. \emph{Rend. Circ. Mat. Palermo} (2) 11 (1962), no. 1, 69--90. \DOI{10.1007/BF02849427}.

\bibitem{ch06:FloritSimon2026}
Florit-Simon E. Equivalence of intrinsic and extrinsic area bounds for minimal surfaces. arXiv:2605.06468v1, 2026.
\DOI{10.48550/arxiv.2605.06468}.

\bibitem{ch16:FGP2026}
Fogagnolo M, Gatti G, Pluda A. Scalar curvature, Inverse Mean Curvature Flow for continuous metrics and applications. arXiv:2612.04138v1, 2026.
\DOI{10.48550/arxiv.2612.04138}.

\bibitem{ch10:Franceschini2026}
F. Franceschini, R. Mazzeo, and P. Minter.
\newblock Minimal surfaces with stratified branching sets.
\newblock arXiv:2603.27168, 2026.
\DOI{10.48550/arxiv.2603.27168}.

\bibitem{ch16:FreireSchwartz2014}
Freire A, Schwartz F. Mass-capacity inequalities for conformally flat manifolds with boundary. Communications in Partial Differential Equations, 2014, {\bf 39}(1): 98--119.
\DOI{10.1080/03605302.2013.851211}.

\bibitem{ch11:GallotMeyer1975}
S. Gallot and D. Meyer, Op\'erateur de courbure et laplacien des formes diff\'erentielles d'une vari\'et\'e riemannienne, Journal de Math\'ematiques Pures et Appliqu\'ees \textbf{54} (1975), 259--284.

\bibitem{ch16:Geroch1973}
Geroch R. Energy extraction. Annals of the New York Academy of Sciences, 1973, {\bf 224}: 108--117.
\DOI{10.1111/j.1749-6632.1973.tb41445.x}.

\bibitem{ch04:GhoussoubYuan2000}
N. Ghoussoub and C. Yuan, Multiple solutions for quasi-linear PDEs involving the critical Sobolev and Hardy exponents, \emph{Trans. Amer. Math. Soc.} {\bf 352} (2000), no. 12, 5703--5743. \DOI{10.1090/S0002-9947-00-02560-5}.

\bibitem{ch02:GhoussoubKang2004}
N.~Ghoussoub and X.~S.~Kang,
\emph{Hardy--Sobolev critical elliptic equations with boundary
singularities},
Ann. Inst. H. Poincar\'e Anal. Non Lin\'eaire \textbf{21} (2004),
no.~6, 767--793.
\DOI{10.1016/j.anihpc.2003.07.002}.

\bibitem{ch02:GhoussoubRobertConcentration2006}
N. Ghoussoub and F. Robert, Concentration estimates for Emden-Fowler equations with boundary singularities and critical growth, \emph{IMRP Int. Math. Res. Pap.} (2006), Article ID 21867, 1--85. \DOI{10.1155/IMRP/2006/21867}.

\bibitem{ch04:GhoussoubRobert2006}
N. Ghoussoub and F. Robert, The effect of curvature on the best constant in the Hardy--Sobolev inequalities, \emph{Geom. Funct. Anal.} {\bf 16} (2006), no. 6, 1201--1245. \DOI{10.1007/s00039-006-0579-2}.

\bibitem{ch02:GhoussoubRobert2016}
N. Ghoussoub and F. Robert, Sobolev inequalities for the Hardy--Schr\"odinger operator: extremals and critical dimensions, \emph{Bull. Math. Sci.} \textbf{6} (2016), no. 1, 89--144. \DOI{10.1007/s13373-015-0075-9}.

\bibitem{ch02:GhoussoubRobert2017}
N.~Ghoussoub and F.~Robert,
\emph{The Hardy--Schr\"odinger operator with interior singularity:
the remaining cases},
Calc. Var. Partial Differential Equations \textbf{56} (2017), no.~5, Paper No.~149. \DOI{10.1007/s00526-017-1238-1}.

\bibitem{ch02:GhoussoubMazumdarRobert2023}
N.~Ghoussoub, S.~Mazumdar, and F.~Robert, \emph{Multiplicity and Stability of the Pohozaev Obstruction for Hardy--Schr\"odinger Equations with Boundary Singularity}, Mem. Amer. Math. Soc. \textbf{285} (2023), no.~1415. \DOI{10.1090/memo/1415}.

\bibitem{ch12:GiaquintaGiusti1982}
Giaquinta M, Giusti E. On the regularity of the minima of variational integrals. Acta Math., 1982, {\bf 148}: 31--46. \DOI{10.1007/BF02392725}.

\bibitem{ch11:Gilbarg1983}
D. Gilbarg and N. S. Trudinger, Elliptic Partial Differential Equations of Second Order, 2nd ed., Springer, Berlin, 1983. \DOI{10.1007/978-3-642-61798-0}

\bibitem{ch05:Giusti1984}
E. Giusti, \emph{Minimal Surfaces and Functions of Bounded Variation}, Monographs in Mathematics 80, Birkh\"{a}user Boston, Boston--Basel--Stuttgart, 1984, xii+240 pp. \DOI{10.1007/978-1-4684-9486-0}. ISBN 0-8176-3153-4; 3-7643-3153-4.

\bibitem{ch15:GrafHafemann2026}
Graf M, Hafemann E. Coordinate isoperimetric mass and a positive mass theorem for distributional scalar curvature. arXiv:2610.08615, 2026.
\DOI{10.48550/arxiv.2610.08615}.

\bibitem{ch11:Greene1979}
R. E. Greene and H. Wu, Function Theory on Manifolds Which Possess a Pole, Lecture Notes in Mathematics \textbf{699}, Springer, Berlin, 1979. \DOI{10.1007/BFb0063413}

\bibitem{ch11:Grigoryan2009}
A. Grigor'yan, Heat Kernel and Analysis on Manifolds, AMS/IP Studies in Advanced Mathematics \textbf{47}, American Mathematical Society, Providence, RI, 2009. \href{https://www.ams.org/publications/authors/books/postpub/amsip-47}{AMS}
\DOI{10.1090/amsip/047}.

\bibitem{ch12:GromovSchoen1992}
Gromov M, Schoen R. Harmonic maps into singular spaces and $p$-adic superrigidity for lattices in groups of rank one. Publ. Math. Inst. Hautes \'Etudes Sci., 1992, {\bf 76}: 165--246. \DOI{10.1007/BF02699433}.

\bibitem{ch05:Gromov1993}
M. Gromov, Positive curvature, macroscopic dimension, spectral gaps and higher signatures, in: S. Gindikin, J. Lepowsky, R. L. Wilson (eds.), \emph{Functional Analysis on the Eve of the 21st Century, Vol. II (New Brunswick, NJ, 1993)}, Progr. Math. 132: 1--213, Birkh\"{a}user Boston, Boston, MA, 1996. \DOI{10.1007/978-1-4612-4098-3\_1}.

\bibitem{ch15:Gromov2023}
Gromov M. Four Lectures on Scalar Curvature. Perspectives in Scalar Curvature. Vol. 1. Hackensack: World Scientific Publishing Co. Pte. Ltd., 2023: 1--514.
\DOI{10.1142/9789811273223_0001}.

\bibitem{ch12:GulliverWhite1989}
Gulliver R, White B. On convergence rates of harmonic maps near points of discontinuity. Max-Planck-Institut f\"ur Mathematik, MPI/87-40, 1987.

\bibitem{ch15:Hafemann2026}
Hafemann E. A low-regularity Riemannian positive mass theorem for non-spin manifolds with distributional curvature. arXiv:2602.03451v2, 2026.
\DOI{10.48550/arxiv.2602.03451}.

\bibitem{ch04:Han1991}
Z.-C. Han, Asymptotic approach to singular solutions for nonlinear elliptic equations involving critical Sobolev exponent, \emph{Ann. Inst. H. Poincar\'e Anal. Non Lin\'eaire} {\bf 8} (1991), no. 2, 159--174.
\DOI{10.1016/s0294-1449(16)30270-0}.

\bibitem{ch10:HanLin2011}
Q. Han and F. Lin.
\newblock Elliptic partial differential equations.
\newblock Second edition, Courant Lecture Notes in Mathematics 1, x+147 pp., American Mathematical Society, 2011.
\newblock \DOI{10.1090/cln/001}.

\bibitem{ch06:HardtSimon1979}
Hardt R, Simon L. Boundary regularity and embedded solutions for the oriented Plateau problem. Annals of Mathematics, {\bf 110}(3) (1979): 439-486.
\DOI{10.2307/1971233}.

\bibitem{ch05:HardtSimon1985}
R. Hardt and L. Simon, Area minimizing hypersurfaces with isolated singularities, \emph{J. Reine Angew. Math.} {\bf 362} (1985), 102--129. \DOI{10.1515/crll.1985.362.102}.

\bibitem{ch12:HardtRiviere2008}
Hardt R, Rivi\`ere T. Connecting rational homotopy type singularities. Acta Math., 2008, {\bf 200}(1): 15--83. \DOI{10.1007/s11511-008-0023-6}.

\bibitem{ch02:Hardy1925}
G.~H.~Hardy,
\emph{Notes on some points in the integral calculus. LX. An
inequality between integrals},
Messenger of Math. \textbf{54} (1925), 150--156.

\bibitem{ch12:Hartman1967}
Hartman P. On homotopic harmonic maps. Canad. J. Math., 1967, {\bf 19}(3): 673--687. \DOI{10.4153/CJM-1967-062-6}.

\bibitem{ch05:HarveyLawson1982}
R. Harvey and H. B. Lawson Jr., Calibrated geometries, \emph{Acta Math.} {\bf 148} (1982), no. 1, 47--157. \DOI{10.1007/BF02392726}.

\bibitem{ch15:Hatcher2002}
Hatcher A. Algebraic Topology. Cambridge: Cambridge University Press, 2002.

\bibitem{ch15:HSY26}
He S, Shi Y, Yu H. Singularity removal rigidity theorems for minimal hypersurfaces in manifolds with nonnegative scalar curvature. arXiv:2602.23705, 2026.
\DOI{10.48550/arxiv.2602.23705}.

\bibitem{ch15:Hebey1996}
Hebey E. Sobolev Spaces on Riemannian Manifolds. Lecture Notes in Mathematics, vol. 1635. Berlin: Springer, 1996.
\DOI{10.1007/bfb0092907}.

\bibitem{ch13:Helein1991}
H\'elein F. R\'egularit\'e des applications faiblement harmoniques entre une surface et une vari\'et\'e riemannienne. C. R. Acad. Sci. Paris S\'er. I Math., 1991, {\bf 312}(8): 591--596.

\bibitem{ch16:Herzlich1997}
Herzlich M. A Penrose-like inequality for the mass of Riemannian asymptotically flat manifolds. Communications in Mathematical Physics, 1997, {\bf 188}(1): 121--133.
\DOI{10.1007/s002200050159}.

\bibitem{ch15:Herzlich2017}
Herzlich M. Universal positive mass theorems. Comm. Math. Phys., 2017, {\bf 351}: 973--992.
\DOI{10.1007/s00220-016-2777-6}.

\bibitem{ch12:HildebrandtKaulWidman1975}
Hildebrandt S, Kaul H, Widman K-O. Harmonic mappings into Riemannian manifolds with non-positive sectional curvature. Math. Scand., 1975, {\bf 37}(2): 257--263. \DOI{10.7146/math.scand.a-11604}.

\bibitem{ch10:Hirsch2016}
J. Hirsch.
\newblock Boundary regularity of Dirichlet minimizing $Q$-valued functions.
\newblock Ann. Sc. Norm. Super. Pisa Cl. Sci. (5) 16(4):1353--1407, 2016.
\newblock MR3616337.
\DOI{10.2422/2036-2145.201408_002}.

\bibitem{ch13:Hirsch2025}
Hirsch J. Nonunique tangent maps at isolated singularities of minimizing $p$-harmonic maps. arXiv:2509.02740v1, 2025.
\DOI{10.48550/arxiv.2509.02740}.

\bibitem{ch16:HKLZ2026}
Hirsch S, Khuri M, Lesourd M, Zhang Y. The hyperboloidal and spacetime positive mass theorem in all dimensions. arXiv:2604.24746v2, 2026.
\DOI{10.48550/arxiv.2604.24746}.

\bibitem{ch06:HoMe3}
Hoffman D, Meeks W H. The strong half-space theorem for minimal surfaces. Inventiones Mathematicae, 1990, {\bf 101}(2): 373-377.
\DOI{10.1007/bf01231506}.

\bibitem{ch05:HongLiWang2024}
H. Hong, H. Li and G. Wang, On $\delta$-stable minimal hypersurfaces in $\mathbb{R}^{n+1}$, \arXiv{2407.03222}v1 (2024).
\DOI{10.48550/arxiv.2407.03222}.

\bibitem{ch05:HongWangMixed2026}
H. Hong and G. Wang, Mixed radial volume comparison under spectral Ricci bounds, \arXiv{2609.02430}v1 (2026).
\DOI{10.48550/arxiv.2609.02430}.

\bibitem{ch05:HongLiWang2026}
H. Hong, H. Li and G. Wang, The stable Bernstein theorem in $\mathbb{R}^{7}$, \arXiv{2609.15720}v2 (2026).
\DOI{10.48550/arxiv.2609.15720}.

\bibitem{ch15:Horowitz1982}
Horowitz G T, Perry M J. Gravitational energy cannot become negative. Phys. Rev. Lett., 1982, {\bf 48}(6): 371--374.
\DOI{10.1103/physrevlett.48.371}.

\bibitem{ch16:HuangWu2015}
Huang L-H, Wu D. The equality case of the Penrose inequality for asymptotically flat graphs. Transactions of the American Mathematical Society, 2015, {\bf 367}(1): 31--47.
\DOI{10.1090/s0002-9947-2014-06090-x}.

\bibitem{ch05:HuiskenIlmanen2001}
G. Huisken and T. Ilmanen, The inverse mean curvature flow and the Riemannian Penrose inequality, \emph{J. Differential Geom.} {\bf 59} (2001), no. 3, 353--437. \DOI{10.4310/jdg/1090349447}.

\bibitem{ch15:ItohTanaka1998}
Itoh J, Tanaka M. The dimension of a cut locus on a smooth Riemannian manifold. Tohoku Mathematical Journal, 1998, {\bf 50}(4): 571--575.
\DOI{10.2748/tmj/1178224899}.

\bibitem{ch02:Jannelli1999}
E.~Jannelli,
\emph{The role played by space dimension in elliptic critical
problems},
J. Differential Equations \textbf{156} (1999), no.~2, 407--426.
\DOI{10.1006/jdeq.1998.3589}.

\bibitem{ch16:JaureguiLee2019}
Jauregui J L, Lee D A. Lower semicontinuity of mass under $C^0$ convergence and Huisken's isoperimetric mass. Journal f\"ur die reine und angewandte Mathematik, 2019, {\bf 756}: 227--257.
\DOI{10.1515/crelle-2017-0007}.

\bibitem{ch13:JiangLiYu2026}
Jiang W, Li C, Yu W. Prescribed singular sets for stationary harmonic maps. arXiv:2609.21443v1, 2026.
\DOI{10.48550/arxiv.2609.21443}.

\bibitem{ch12:Jin1992}
Jin Z. Liouville theorems for harmonic maps. Invent. Math., 1992, {\bf 108}(1): 1--10. \DOI{10.1007/BF02100594}.

\bibitem{ch06:JXa2}
Jorge L, Xavier F. A complete minimal surface in $\mathbb R^3$ between two parallel planes. Annals of Mathematics (2), 1980, {\bf 112}(1): 203--206. \DOI{10.2307/1971325}.

\bibitem{ch12:JostXinYang2012}
Jost J, Xin Y L, Yang L. The regularity of harmonic maps into spheres and applications to Bernstein problems. J. Differential Geom., 2012, {\bf 90}(1): 131--176. \DOI{10.4310/jdg/1335209491}.

\bibitem{ch16:KhuriWeinsteinYamada2017}
Khuri M, Weinstein G, Yamada S. Proof of the Riemannian Penrose inequality with charge for multiple black holes. Journal of Differential Geometry, 2017, {\bf 106}(3): 451--498. \DOI{10.4310/jdg/1500084023}.

\bibitem{ch16:KWW2026}
Khuri M, Wang J, Wang J. Riemannian positive mass theorem in all dimensions in the presence of low-codimension singularities. arXiv:2606.23529v2, 2026.
\DOI{10.48550/arxiv.2606.23529}.

\bibitem{ch16:Koerber2023}
Koerber T. The Riemannian Penrose inequality for asymptotically flat manifolds with non-compact boundary. Journal of Differential Geometry, 2023, {\bf 124}(2): 317--379.
\DOI{10.4310/jdg/1686931603}.

\bibitem{ch12:KombeOzaydin2009}
Kombe I, \"Ozayd{\i}n M. Improved Hardy and Rellich inequalities on Riemannian manifolds. Trans. Amer. Math. Soc., 2009, {\bf 361}(12): 6191--6203. \DOI{10.1090/S0002-9947-09-04642-X}.

\bibitem{ch03:Koenig23}
T.~K\"onig,
\emph{On the sharp constant in the Bianchi--Egnell stability
inequality},
Bull. Lond. Math. Soc. \textbf{55} (2023), no.~4, 2070--2075; see also
arXiv:2210.08482.
\DOI{10.1112/blms.12837}.

\bibitem{ch04:KonigLaurain2025}
T. K\"onig and P. Laurain, Multibubble blow-up analysis for the Brezis--Nirenberg problem in three dimensions, arXiv:2208.12337v4 (2025).
\DOI{10.48550/arxiv.2208.12337}.

\bibitem{ch10:KWHarmonic2013}
B. Krummel and N. Wickramasekera.
\newblock Fine properties of branch point singularities: two-valued harmonic functions.
\newblock arXiv:1311.0923v1, 2013.
\DOI{10.48550/arxiv.1311.0923}.

\bibitem{ch10:KWDirichlet2018}
B. Krummel and N. Wickramasekera.
\newblock Fine properties of branch point singularities: Dirichlet energy minimizing multi-valued functions.
\newblock arXiv:1711.06222v2, 2018.
\DOI{10.48550/arxiv.1711.06222}.

\bibitem{ch10:KWStationary2021}
B. Krummel and N. Wickramasekera.
\newblock Fine properties of branch point singularities: stationary two-valued graphs and stable minimal hypersurfaces near points of density $<3$.
\newblock arXiv:2111.12246v1, 2021.
\DOI{10.48550/arxiv.2111.12246}.

\bibitem{ch10:KMW2026}
B. Krummel, P. Minter, and N. Wickramasekera.
\newblock A branch set stratification for stationary varifolds with epsilon-regularity.
\newblock arXiv:2606.01511v1, 2026.
\DOI{10.48550/arxiv.2606.01511}.

\bibitem{ch10:KWPlanar2023}
B. Krummel and N. Wickramasekera.
\newblock Analysis of singularities of area-minimizing currents, Part I: planar frequency, branch points of rapid decay, and weak locally uniform approximation.
\newblock arXiv:2304.10653v2, 2026.
\DOI{10.48550/arxiv.2304.10653}.

\bibitem{ch10:KWPartIII2026}
B. Krummel and N. Wickramasekera.
\newblock Analysis of singularities of area-minimizing currents, Part III: branch points of planar frequency $\ne2$, higher order asymptotics, and the local topology.
\newblock arXiv:2607.13356v1, 2026.
\DOI{10.48550/arxiv.2607.13356}.

\bibitem{ch05:Lam2011}
M.-K. G. Lam, The graph cases of the Riemannian positive mass and Penrose inequalities in all dimensions, \arXiv{1010.4256}v1 (2010).
\DOI{10.48550/arxiv.1010.4256}.

\bibitem{ch11:Ledoux2000}
M. Ledoux, The geometry of Markov diffusion generators, Annales de la Facult\'e des Sciences de Toulouse: Math\'ematiques, S\'erie 6 \textbf{9} (2000), no. 2, 305--366. \DOI{10.5802/afst.962}

\bibitem{ch15:Lee1987}
Lee J M, Parker T H. The Yamabe problem. Bulletin of the American Mathematical Society, 1987, {\bf 17}(1): 37--91.
\DOI{10.1090/s0273-0979-1987-15514-5}.

\bibitem{ch16:LeeSormani2012}
Lee D A, Sormani C. Near-equality of the Penrose inequality for rotationally symmetric Riemannian manifolds. Annales Henri Poincar\'e, 2012, {\bf 13}(7): 1537--1556. \DOI{10.1007/s00023-012-0172-1}.

\bibitem{ch15:LeeLeFloch2015}
Lee D A, LeFloch P G. The positive mass theorem for manifolds with distributional curvature. Communications in Mathematical Physics, 2015, {\bf 339}(1): 99--120.
\DOI{10.1007/s00220-015-2414-9}.

\bibitem{ch15:LeeLitzingerSimon2026}
Lee M-C, Litzinger F, Simon M. Spaces with distributional scalar curvature bounded from below: Optimal regularity and positive mass. arXiv:2606.23272, 2026.
\DOI{10.48550/arxiv.2606.23272}.

\bibitem{ch15:LeFloch2026Weak}
LeFloch P G. The positive mass theorem under integral decay and weak regularity. arXiv:2611.41867, 2026.
\DOI{10.48550/arxiv.2611.41867}.

\bibitem{ch16:Lesourd2024}
Lesourd M, Unger R, Yau S T. The positive mass theorem with arbitrary ends. Journal of Differential Geometry, 2024, {\bf 128}(1): 257--293.
\DOI{10.4310/jdg/1721075263}.

\bibitem{ch11:LiYau1980}
P. Li and S.-T. Yau, Estimates of eigenvalues of a compact Riemannian manifold, in: Geometry of the Laplace Operator, Proceedings of Symposia in Pure Mathematics \textbf{36}, American Mathematical Society, Providence, RI, 1980, 205--239. \DOI{10.1090/pspum/036/573435}

\bibitem{ch11:LiYau1986}
P. Li and S.-T. Yau, On the parabolic kernel of the Schr\"odinger operator, Acta Mathematica \textbf{156} (1986), no. 3--4, 153--201. \DOI{10.1007/BF02399203}

\bibitem{ch15:LiTam1987}
Li P, Tam L-F. Symmetric Green's functions on complete manifolds. American Journal of Mathematics, 1987, {\bf 109}(6): 1129--1154.
\DOI{10.2307/2374588}.

\bibitem{ch11:Li1992}
P. Li and L. F. Tam, Harmonic functions and the structure of complete manifolds, Journal of Differential Geometry \textbf{35} (1992), no. 2, 359--383. \DOI{10.4310/jdg/1214448079}

\bibitem{ch11:Li2005}
X. D. Li, Liouville theorems for symmetric diffusion operators on complete Riemannian manifolds, Journal de Math\'ematiques Pures et Appliqu\'ees \textbf{84} (2005), no. 10, 1295--1361. \DOI{10.1016/j.matpur.2005.04.002}

\bibitem{ch12:LiWang2010}
Li Y, Wang Y. A weak energy identity and the length of necks for a sequence of Sacks--Uhlenbeck $\alpha$-harmonic maps. Adv. Math., 2010, {\bf 225}(3): 1134--1184. \DOI{10.1016/j.aim.2010.03.020}. Author version: arXiv:0804.4404v2, 2008.

\bibitem{ch11:Li2012}
P. Li, Geometric Analysis, Cambridge Studies in Advanced Mathematics \textbf{134}, Cambridge University Press, Cambridge, 2012. \DOI{10.1017/CBO9781139105798}

\bibitem{ch10:LiZhou2021}
M. M.-c. Li and X. Zhou.
\newblock Min-max theory for free boundary minimal hypersurfaces, I: Regularity theory.
\newblock J. Differential Geom. 118(3):487--553, 2021.
\newblock \DOI{10.4310/jdg/1625860624}.

\bibitem{ch07:LiWang2025}
Y. Li and Z. Wang, Minimal hypersurfaces for generic metrics in dimension 8, \emph{Invent. Math.} {\bf 240} (2025), 1193--1303. \DOI{10.1007/s00222-025-01333-0}. \arXiv{2205.01047} (2022).

\bibitem{ch14:LiRegularitySurvey2026}
Li S. A brief introduction to the regularity theory of minimising harmonic maps. arXiv:2609.23497v1, 2026.
\DOI{10.48550/arxiv.2609.23497}.

\bibitem{ch13:LiWangNonstationary2026}
Li S, Wang Z. A stationary harmonic map with a nonstationary tangent map. arXiv:2610.17938v1, 2026.
\DOI{10.48550/arxiv.2610.17938}.

\bibitem{ch05:LiXia2025}
J. Li and C. Xia, Stable anisotropic minimal hypersurfaces in $\mathbb{R}^{5}$ and $\mathbb{R}^{6}$, \emph{J. Geom. Anal.} {\bf 36} (2026), no. 9, Article 312. \DOI{10.1007/s12220-026-02535-5}. \arXiv{2505.16595} (2025).

\bibitem{ch11:Lichnerowicz1958}
A. Lichnerowicz, G\'eom\'etrie des Groupes de Transformations, Dunod, Paris, 1958.

\bibitem{ch03:LiebLoss}
E.~H.~Lieb, M.~Loss,
\emph{Analysis},
Second edition, Graduate Studies in Mathematics \textbf{14},
American Mathematical Society, Providence, RI, 2001.
\DOI{10.1090/gsm/014}.

\bibitem{ch12:Lin1999}
Lin F-H. Gradient estimates and blow-up analysis for stationary harmonic maps. Ann. of Math. (2), 1999, {\bf 149}(3): 785--829. \DOI{10.2307/121073}.

\bibitem{ch12:LinRiviere2002}
Lin F-H, Rivi\`ere T. Energy quantization for harmonic maps. Duke Math. J., 2002, {\bf 111}(1): 177--193. \DOI{10.1215/S0012-7094-02-11116-8}.

\bibitem{ch12:LinWangStable2006}
Lin F H, Wang C Y. Stable stationary harmonic maps to spheres. Acta Math. Sin. (Engl. Ser.), 2006, {\bf 22}(2): 319--330. \DOI{10.1007/s10114-005-0673-7}.

\bibitem{ch14:LinWang2008}
Lin F-H, Wang C-Y. \textit{The Analysis of Harmonic Maps and Their Heat Flows}. World Scientific, Hackensack, NJ, 2008, pp. xii+267. \DOI{10.1142/6679}.

\bibitem{ch03:Lions84a}
P.-L.~Lions,
\emph{The concentration-compactness principle in the calculus of
variations. The locally compact case, part 1},
Ann. Inst. H. Poincar\'e Anal. Non Lin\'eaire \textbf{1} (1984),
no.~2, 109--145.
\DOI{10.1016/s0294-1449(16)30428-0}.

\bibitem{ch03:Lions84b}
P.-L.~Lions,
\emph{The concentration-compactness principle in the calculus of
variations. The locally compact case, part 2},
Ann. Inst. H. Poincar\'e Anal. Non Lin\'eaire \textbf{1} (1984),
no.~4, 223--283.
\DOI{10.1016/s0294-1449(16)30422-x}.

\bibitem{ch04:Lions1985I}
P.-L. Lions, The concentration-compactness principle in the calculus of variations. The limit case, Part 1, \emph{Rev. Mat. Iberoam.} {\bf 1} (1985), no. 1, 145--201. \DOI{10.4171/RMI/6}.

\bibitem{ch04:Lions1985II}
P.-L. Lions, The concentration-compactness principle in the calculus of variations. The limit case, Part 2, \emph{Rev. Mat. Iberoam.} {\bf 1} (1985), no. 2, 45--121. \DOI{10.4171/RMI/12}.

\bibitem{ch07:Liu2026}
Z. Liu, On a conjecture of Almgren: area-minimizing submanifolds with fractal singular sets, \emph{Ann. of Math. (2)} {\bf 204} (2026), no. 3, 989--1026. \DOI{10.4007/annals.2026.204.3.3}. \arXiv{2110.13137}v7 (2025).

\bibitem{ch15:Lohkamp2006}
Lohkamp J. The higher dimensional positive mass theorem I. arXiv:math/0608795, 2006.
\DOI{10.48550/arxiv.math/0608795}.

\bibitem{ch16:LuMiao2021}
Lu S, Miao P. Rigidity of Riemannian Penrose inequality with corners and its implications. Journal of Functional Analysis, 2021, {\bf 281}(10): Paper No. 109231, 11 pp.
\DOI{10.1016/j.jfa.2021.109231}.

\bibitem{ch10:LucheseSmall2026}
M. Luchese.
\newblock $C^{1,\alpha}$ regularity of $W^{2,2}$ $Q$-valued maps with small Laplacian.
\newblock arXiv:2611.17317v1, 2026.
\DOI{10.48550/arxiv.2611.17317}.

\bibitem{ch10:Luchese2026}
M. Luchese.
\newblock Perturbative Schauder estimates for $Q$-valued quasilinear elliptic systems and a sharp dimension bound for branch sets of stationary graphs.
\newblock arXiv:2609.12950v1, 2026.
\DOI{10.48550/arxiv.2609.12950}.

\bibitem{ch10:Sheetwise2026}
M. Luchese.
\newblock Sheetwise stationarity for stationary unions of $C^{1,\alpha}$ graphs.
\newblock arXiv:2611.26148v1, 2026.
\DOI{10.48550/arxiv.2611.26148}.

\bibitem{ch15:Lucietti2021}
Lucietti J. All higher-dimensional Majumdar--Papapetrou black holes. Annales Henri Poincaré, 2021, {\bf 22}(7): 2437--2450.
\DOI{10.1007/s00023-021-01037-0}.

\bibitem{ch16:LundgrenMeco2026}
Lundgren S, Meco B. A generalization of the ADM mass for asymptotically Euclidean manifolds of weak regularity. Geometriae Dedicata, 2026, {\bf 220}(2): Article 18. \DOI{10.1007/s10711-025-01064-9}.

\bibitem{ch16:MantoulidisMiaoTam2020}
Mantoulidis C, Miao P, Tam L-F. Capacity, quasi-local mass, and singular fill-ins. Journal f\"ur die reine und angewandte Mathematik, 2020, {\bf 768}: 55--92.
\DOI{10.1515/crelle-2019-0040}.

\bibitem{ch16:Mars2009}
Mars M. Present status of the Penrose inequality. Classical and Quantum Gravity, 2009, {\bf 26}(19): 193001.
\DOI{10.1088/0264-9381/26/19/193001}.

\bibitem{ch05:Mazet2025}
L. Mazet, Stable minimal hypersurfaces in $\mathbb R^6$, \arXiv{2405.14676}v1 (2024).
\DOI{10.48550/arxiv.2405.14676}.

\bibitem{ch16:MazurowskiYao2025Conformal}
Mazurowski L, Yao X. Mass, conformal capacity, and the volumetric Penrose inequality. Communications in Analysis and Geometry, 2025, {\bf 33}(10): 2355--2394. \DOI{10.4310/CAG.260419225838}.

\bibitem{ch15:MazurowskiYao2026}
Mazurowski L, Yao X. A positive mass theorem for continuous metrics. arXiv:2606.19123, 2026.
\DOI{10.48550/arxiv.2606.19123}.

\bibitem{ch16:McCormickMiao2019}
McCormick S, Miao P. On a Penrose-like inequality in dimensions less than eight. International Mathematics Research Notices, 2019, (7): 2069--2084.
\DOI{10.1093/imrn/rnx181}.

\bibitem{ch05:MeeksRosenberg2005}
W. H. Meeks III and H. Rosenberg, The uniqueness of the helicoid, \emph{Ann. of Math. (2)} {\bf 161} (2005), no. 2, 727--758. \DOI{10.4007/annals.2005.161.727}.

\bibitem{ch05:MeeksPerez2011}
W. H. Meeks III and J. P\'{e}rez, The classical theory of minimal surfaces, \emph{Bull. Amer. Math. Soc. (N.S.)} {\bf 48} (2011), no. 3, 325--407. \DOI{10.1090/S0273-0979-2011-01334-9}.

\bibitem{ch09:MenneSobolev2016}
U. Menne. Sobolev functions on varifolds. \emph{Proceedings of the London Mathematical Society} (3) 113 (2016), no. 6, 725--774. \DOI{10.1112/plms/pdw023}; \href{https://arxiv.org/abs/1509.01178}{arXiv:1509.01178}.

\bibitem{ch08:MenneWeak2016}
U. Menne. Weakly differentiable functions on varifolds. \emph{Indiana University Mathematics Journal} 65 (2016), no. 3, 977--1088. \DOI{10.1512/iumj.2016.65.5829}; \href{https://arxiv.org/abs/1411.3287}{arXiv:1411.3287}.

\bibitem{ch09:MenneCorrigendum2026}
U. Menne. Corrigendum. Sobolev functions on varifolds. \emph{Proceedings of the London Mathematical Society} (3) 132 (2026), no. 5, Paper No. e70164, 2 pp. \DOI{10.1112/plms.70164}.

\bibitem{ch15:Meyers1963}
Meyers N. An expansion about infinity for solutions of linear elliptic equations. Journal of Mathematics and Mechanics, 1963, {\bf 12}(2): 247--264.
\DOI{10.1512/iumj.1963.12.12017}.

\bibitem{ch16:Miao2002}
Miao P. Positive mass theorem on manifolds admitting corners along a hypersurface. Advances in Theoretical and Mathematical Physics, 2002, {\bf 6}(6): 1163--1182.
\DOI{10.4310/atmp.2002.v6.n6.a4}.

\bibitem{ch16:Miao2009}
Miao P. On a localized Riemannian Penrose inequality. Communications in Mathematical Physics, 2009, {\bf 292}(1): 271--284.
\DOI{10.1007/s00220-009-0834-0}.

\bibitem{ch16:MiaoTam2016}
Miao P, Tam L-F. Evaluation of the ADM mass and center of mass via the Ricci tensor. Proceedings of the American Mathematical Society, 2016, {\bf 144}(2): 753--761.
\DOI{10.1090/proc12726}.

\bibitem{ch08:MichaelSimon1973}
J. H. Michael and L. M. Simon. Sobolev and mean-value inequalities on generalized submanifolds of $\mathbb R^n$. \emph{Communications on Pure and Applied Mathematics} 26 (1973), no. 3, 361--379. \DOI{10.1002/cpa.3160260305}.

\bibitem{ch10:MW2024}
P. Minter and N. Wickramasekera.
\newblock A structure theory for stable codimension 1 integral varifolds with applications to area minimising hypersurfaces mod $p$.
\newblock J. Amer. Math. Soc. 37(3):861--927, 2024.
\newblock \DOI{10.1090/jams/1032}.

\bibitem{ch10:Minter2025a}
P. Minter.
\newblock A Campanato regularity theory for multi-valued functions with applications to minimal surface regularity theory.
\newblock J. Funct. Anal. 289(1):110908, 45 pp., 2025.
\newblock \DOI{10.1016/j.jfa.2025.110908}.

\bibitem{ch10:Minter2025b}
P. Minter.
\newblock The structure of stable codimension one integral varifolds near classical cones of density $5/2$.
\newblock J. Differential Geom. 129(3):725--863, 2025.
\newblock \DOI{10.4310/jdg/1740137864}.

\bibitem{ch10:MX2026}
P. Minter and Z.~Y. Xiao.
\newblock An optimal regularity theory for immersed stable minimal hypersurfaces with small singular set.
\newblock arXiv:2605.05041v1, 2026.
\DOI{10.48550/arxiv.2605.05041}.

\bibitem{ch10:MinterStanbury2026}
P. Minter and S. Stanbury.
\newblock Area minimising hypersurfaces mod $p$ do not admit immersed branch points.
\newblock arXiv:2603.03100v1, 2026.
\DOI{10.48550/arxiv.2603.03100}.

\bibitem{ch05:Mooney2022}
C. Mooney, Entire solutions to equations of minimal surface type in six dimensions, \emph{J. Eur. Math. Soc.} {\bf 24} (2022), no. 12, 4353--4361. \DOI{10.4171/JEMS/1202}.

\bibitem{ch05:MooneyYang2023}
C. Mooney and Y. Yang, The anisotropic Bernstein problem, \emph{Invent. Math.} {\bf 235} (2024), no. 1, 211--232. \DOI{10.1007/s00222-023-01222-4}. \arXiv{2209.15551} (2022).

\bibitem{ch11:Moser1961}
J. Moser, On Harnack's theorem for elliptic differential equations, Communications on Pure and Applied Mathematics \textbf{14} (1961), no. 3, 577--591. \DOI{10.1002/cpa.3160140329}

\bibitem{ch12:MunteanuWangJDG}
Munteanu O, Wang J. Smooth metric measure spaces with non-negative curvature. Comm. Anal. Geom., 2011, {\bf 19}(3): 451--486. \DOI{10.4310/CAG.2011.v19.n3.a1}.

\bibitem{ch11:Munteanu2012}
O. Munteanu and J. Wang, Analysis of weighted Laplacian and applications to Ricci solitons, Communications in Analysis and Geometry \textbf{20} (2012), no. 1, 55--94. \DOI{10.4310/CAG.2012.v20.n1.a3}; \href{https://arxiv.org/abs/1112.3027v1}{arXiv:1112.3027v1}

\bibitem{ch11:MunteanuWang2014}
O. Munteanu and J. Wang, Geometry of manifolds with densities, Advances in Mathematics \textbf{259} (2014), 269--305. \DOI{10.1016/j.aim.2014.03.023}

\bibitem{ch04:MussoPistoia2002}
M. Musso and A. Pistoia, Multispike solutions for a nonlinear elliptic problem involving the critical Sobolev exponent, \emph{Indiana Univ. Math. J.} {\bf 51} (2002), no. 3, 541--579. \DOI{10.1512/iumj.2002.51.2199}.

\bibitem{ch10:NV2017}
A. Naber and D. Valtorta.
\newblock Rectifiable--Reifenberg and the regularity of stationary and minimizing harmonic maps.
\newblock Ann. of Math. (2) 185(1):131--227, 2017.
\newblock \DOI{10.4007/annals.2017.185.1.3}.

\bibitem{ch12:NaberValtortaVolume2017}
Naber A, Valtorta D. Volume estimates on the critical sets of solutions to elliptic PDEs. Comm. Pure Appl. Math., 2017, {\bf 70}(10): 1835--1897. \DOI{10.1002/cpa.21708}.

\bibitem{ch12:NaberValtortaApprox2018}
Naber A, Valtorta D. Stratification for the singular set of approximate harmonic maps. Math. Z., 2018, {\bf 290}(3--4): 1415--1455. \DOI{10.1007/s00209-018-2068-3}.

\bibitem{ch12:NaberValtortaYangMills2019}
Naber A, Valtorta D. Energy identity for stationary Yang--Mills. Invent. Math., 2019, {\bf 216}(3): 847--925. \DOI{10.1007/s00222-019-00854-9}.

\bibitem{ch12:NaberValtortaVeronelli2019}
Naber A, Valtorta D, Veronelli G. Quantitative regularity for $p$-harmonic maps. Comm. Anal. Geom., 2019, {\bf 27}(1): 111--159. \DOI{10.4310/CAG.2019.v27.n1.a4}.

\bibitem{ch10:NV2020}
A. Naber and D. Valtorta.
\newblock The singular structure and regularity of stationary varifolds.
\newblock J. Eur. Math. Soc. 22(10):3305--3382, 2020.
\newblock \DOI{10.4171/JEMS/987}.

\bibitem{ch13:NaberValtortaEnergy2026}
Naber A, Valtorta D. Energy identity for stationary harmonic maps. Peking Math. J., 2026, online publication, 16 October 2026. \DOI{10.1007/s42543-026-00126-5}. arXiv:2401.02242v3, 2026.

\bibitem{ch06:Na1}
N. Nadirashvili. Hadamard\'s and Calabi--Yau\'s conjectures on negatively curved and minimal surfaces. Invent. Math., 1996, {\bf 126}(3): 457--465. \DOI{10.1007/s002220050106}.

\bibitem{ch16:Nerz2015}
Nerz C. Foliations by stable spheres with constant mean curvature for isolated systems without asymptotic symmetry. Calculus of Variations and Partial Differential Equations, 2015, {\bf 54}(2): 1911--1946.
\DOI{10.1007/s00526-015-0849-7}.

\bibitem{ch03:NiTakagi91}
W.-M.~Ni, I.~Takagi,
\emph{On the shape of least-energy solutions to a semilinear Neumann
problem},
Comm. Pure Appl. Math. \textbf{44} (1991), no.~7, 819--851.
\DOI{10.1002/cpa.3160440705}.

\bibitem{ch01:NPT}
W.-M. Ni, X. Pan and I. Takagi, \emph{Singular behavior of
least-energy solutions of a semilinear Neumann problem involving
critical Sobolev exponents}, Duke Math. J. \textbf{67} (1992),
1--20.
\DOI{10.1215/s0012-7094-92-06701-9}.

\bibitem{ch05:Osserman1986}
R. Osserman, \emph{A Survey of Minimal Surfaces}, 2nd ed., Dover, New York, 1986, vi+207 pp. ISBN 0-486-64998-9.

\bibitem{ch16:Penrose1973}
Penrose R. Naked singularities. Annals of the New York Academy of Sciences, 1973, {\bf 224}(1): 125--134. \DOI{10.1111/j.1749-6632.1973.tb41447.x}.

\bibitem{ch14:Petersen2016}
Petersen P. \textit{Riemannian Geometry}. Third edition, Graduate Texts in Mathematics 171, Springer, Cham, 2016, pp. xviii+499. \DOI{10.1007/978-3-319-26654-1}.

\bibitem{ch12:PetersenWink2021}
Petersen P, Wink M. New curvature conditions for the Bochner technique. Invent. Math., 2021, {\bf 224}(1): 33--54. \DOI{10.1007/s00222-020-01003-3}.

\bibitem{ch11:PigolaRigoliSetti2005}
S. Pigola, M. Rigoli, and A. G. Setti, Maximum Principles on Riemannian Manifolds and Applications, Memoirs of the American Mathematical Society \textbf{174} (2005), no. 822. \DOI{10.1090/memo/0822}

\bibitem{ch01:PST}
A. Pistoia, A. Salda\~na and H. Tavares, \emph{Existence of solutions
to a slightly supercritical pure Neumann problem}, SIAM J. Math. Anal.
\textbf{55} (2023), 3844--3887.
\DOI{10.1137/22m1520360}.

\bibitem{ch05:Pog1981}
A. V. Pogorelov, On the stability of minimal surfaces, \emph{Dokl. Akad. Nauk SSSR} {\bf 260} (1981), no. 2, 293--295 (Russian). English translation: \emph{Soviet Math. Dokl.} {\bf 24} (1981), 274--276.

\bibitem{ch02:Pohozaev1965}
S.~I. Pohozaev, \emph{On the eigenfunctions of the equation $\Delta u+\lambda f(u)=0$}, Dokl. Akad. Nauk SSSR \textbf{165} (1965), 36--39 (Russian); English translation: \emph{Soviet Math. Dokl.} \textbf{6} (1965), 1408--1411.

\bibitem{ch12:Riviere1995}
Rivi\`ere T. Everywhere discontinuous harmonic maps into spheres. Acta Math., 1995, {\bf 175}(2): 197--226. \DOI{10.1007/BF02393305}.

\bibitem{ch12:Riviere2007}
Rivi\`ere T. Conservation laws for conformally invariant variational problems. Invent. Math., 2007, {\bf 168}(1): 1--22. \DOI{10.1007/s00222-006-0023-0}.

\bibitem{ch12:RiviereStruwe2008}
Rivi\`ere T, Struwe M. Partial regularity for harmonic maps, and related problems. Comm. Pure Appl. Math., 2008, {\bf 61}(4): 451--463. \DOI{10.1002/cpa.20205}.

\bibitem{ch02:Salo2014UCP}
M.~Salo (ed.), \emph{Unique continuation for elliptic equations}, lecture notes, Fall 2014, Department of Mathematics and Statistics, University of Jyv\"askyl\"a. \url{https://www.jyu.fi/en/file-download/download/public/11763}

\bibitem{ch11:SaloffCoste1992}
L. Saloff-Coste, Uniformly elliptic operators on Riemannian manifolds, Journal of Differential Geometry \textbf{36} (1992), no. 2, 417--450. \DOI{10.4310/jdg/1214448748}

\bibitem{ch12:Sampson1978}
Sampson J H. Some properties and applications of harmonic mappings. Ann. Sci. \'Ecole Norm. Sup\'er. (4), 1978, {\bf 11}(2): 211--228. \DOI{10.24033/asens.1344}.

\bibitem{ch08:SchoenSimonYau1975}
R. Schoen, L. Simon, and S.-T. Yau. Curvature estimates for minimal hypersurfaces. \emph{Acta Mathematica} 134 (1975), no. 3--4, 275--288. \DOI{10.1007/BF02392104}.

\bibitem{ch15:Schoen1979}
Schoen R, Yau S T. On the proof of the positive mass conjecture in general relativity. Communications in Mathematical Physics, 1979, {\bf 65}(1): 45--76.
\DOI{10.1007/bf01940959}.

\bibitem{ch15:SchoenYau1981}
Schoen R, Yau S T. Proof of the positive mass theorem. II. Communications in Mathematical Physics, 1981, {\bf 79}(2): 231--260.
\DOI{10.1007/bf01942062}.

\bibitem{ch05:SchoenSimon1981}
R. Schoen and L. Simon, Regularity of stable minimal hypersurfaces, \emph{Comm. Pure Appl. Math.} {\bf 34} (1981), no. 6, 741--797. \DOI{10.1002/cpa.3160340603}.

\bibitem{ch13:SchoenUhlenbeck1982}
Schoen R, Uhlenbeck K. A regularity theory for harmonic maps. J. Differential Geom., 1982, {\bf 17}(2): 307--335. \DOI{10.4310/jdg/1214436923}.

\bibitem{ch14:SchoenUhlenbeck1983}
Schoen R, Uhlenbeck K. Boundary regularity and the Dirichlet problem for harmonic maps. J. Differential Geom., 1983, {\bf 18}(2): 253--268. \DOI{10.4310/jdg/1214437663}.

\bibitem{ch06:Schoen1984}
R. Schoen. Estimates for stable minimal surfaces in three-dimensional manifolds. In: \textit{Seminar on Minimal Submanifolds}, Ann. of Math. Stud. 103, Princeton Univ. Press, Princeton, 1983, pp. 111--126. \DOI{10.1515/9781400881437-006}.

\bibitem{ch15:Schoen1989}
Schoen R. Variational theory for the total scalar curvature functional for Riemannian metrics and related topics. Topics in Calculus of Variations (Montecatini Terme, 1987). Lecture Notes in Mathematics, vol. 1365. Berlin: Springer-Verlag, 1989: 120--154.
\DOI{10.1007/bfb0089180}.

\bibitem{ch11:Schoen1994}
R. Schoen and S.-T. Yau, Lectures on Differential Geometry, International Press, Somerville, MA, 1994.

\bibitem{ch10:SchoenYau2019}
R. Schoen and S.-T. Yau.
\newblock Positive scalar curvature and minimal hypersurface singularities.
\newblock Surv. Differ. Geom. 24:441--480, 2019.
\newblock \DOI{10.4310/SDG.2019.v24.n1.a10}.

\bibitem{ch10:Sharp2017}
B. Sharp.
\newblock Compactness of minimal hypersurfaces with bounded index.
\newblock J. Differential Geom. 106(2):317--339, 2017.
\newblock \DOI{10.4310/jdg/1497405628}.

\bibitem{ch05:ShenYe1996}
Y. Shen and R. Ye, On stable minimal surfaces in manifolds of positive bi-Ricci curvatures, \emph{Duke Math. J.} {\bf 85} (1996), no. 1, 109--116. \DOI{10.1215/S0012-7094-96-08505-1}.

\bibitem{ch16:ShiWangYu2019}
Shi Y, Wang W, Yu H. On the rigidity of Riemannian--Penrose inequality for asymptotically flat 3-manifolds with corners. Mathematische Zeitschrift, 2019, {\bf 291}(1--2): 569--589.
\DOI{10.1007/s00209-018-2095-0}.

\bibitem{ch15:SWWZ24}
Shi Y, Wang J, Wu R, Zhu J. On open manifolds admitting no complete metric with positive scalar curvature. Annales de l'Institut Fourier, 2026, {\bf 76}(6): 2397--2431.
\DOI{10.5802/aif.3762}.

\bibitem{ch05:Simon1976}
L. Simon, Remarks on curvature estimates for minimal hypersurfaces, \emph{Duke Math. J.} {\bf 43} (1976), no. 3, 545--553. \DOI{10.1215/S0012-7094-76-04344-1}.

\bibitem{ch05:Simon1977}
L. Simon, On some extensions of Bernstein's theorem, \emph{Math. Z.} {\bf 154} (1977), no. 3, 265--273. \DOI{10.1007/BF01214329}.

\bibitem{ch10:Simon1983}
L. Simon.
\newblock Lectures on geometric measure theory.
\newblock Proceedings of the Centre for Mathematical Analysis 3, vii+272 pp., Australian National University, 1983.
\newblock ISBN \texttt{0-86784-429-9}.

\bibitem{ch10:Simon1993}
L. Simon.
\newblock Cylindrical tangent cones and the singular set of minimal submanifolds.
\newblock J. Differential Geom. 38(3):585--652, 1993.
\newblock \DOI{10.4310/jdg/1214454484}.

\bibitem{ch14:Simon1996EnergyMinimizing}
Simon L. \textit{Theorems on Regularity and Singularity of Energy Minimizing Maps}. Lectures in Mathematics ETH Z\"urich, Birkh\"auser Verlag, Basel, 1996, pp. viii+152. Based on lecture notes by Norbert Hungerb\"uhler. \DOI{10.1007/978-3-0348-9193-6}.

\bibitem{ch10:SW2007}
L. Simon and N. Wickramasekera.
\newblock Stable branched minimal immersions with prescribed boundary.
\newblock J. Differential Geom. 75(1):143--173, 2007.
\newblock \DOI{10.4310/jdg/1175266256}.

\bibitem{ch08:SimonGMT2014}
L. Simon. \emph{Introduction to Geometric Measure Theory}. Tsinghua Lectures, revised online text, 2014. \url{https://web.stanford.edu/class/math285/ts-gmt.pdf}.

\bibitem{ch10:SimonWickramasekera2016}
L. Simon and N. Wickramasekera.
\newblock A frequency function and singular set bounds for branched minimal immersions.
\newblock Comm. Pure Appl. Math. 69(7):1213--1258, 2016.
\newblock \DOI{10.1002/cpa.21642}.

\bibitem{ch10:Simon2018GMT}
L. Simon.
\newblock Introduction to geometric measure theory.
\newblock Revised lecture notes, 2018.
\newblock \url{https://math.stanford.edu/~lms/ntu-gmt-text.pdf}.

\bibitem{ch07:Simon2021}
L. Simon, A Liouville-type theorem for stable minimal hypersurfaces, \emph{Ars Inveniendi Analytica} (2021), Paper No. 5, 35 pp. \DOI{10.15781/hk9g-zz18}. \arXiv{2101.06404} (2021).

\bibitem{ch10:Simon2023Arbitrary}
L. Simon.
\newblock Stable minimal hypersurfaces in $\mathbb R^{N+1+\ell}$ with singular set an arbitrary closed $K\subset\{0\}\times\mathbb R^\ell$.
\newblock Ann. of Math. (2) 197(3):1205--1234, 2023.
\newblock \DOI{10.4007/annals.2023.197.3.4}.

\bibitem{ch08:Simons1968}
J. Simons. Minimal varieties in Riemannian manifolds. \emph{Annals of Mathematics} (2) 88 (1968), no. 1, 62--105. \DOI{10.2307/1970556}.

\bibitem{ch04:Smets2005}
D. Smets, Nonlinear Schr\"odinger equations with Hardy potential and critical nonlinearities, \emph{Trans. Amer. Math. Soc.} {\bf 357} (2005), no. 7, 2909--2938. \DOI{10.1090/S0002-9947-04-03769-9}.

\bibitem{ch08:Song2023}
A. Song. Morse index, Betti numbers, and singular set of bounded area minimal hypersurfaces. \emph{Duke Mathematical Journal} 172 (2023), no. 11, 2073--2147. \DOI{10.1215/00127094-2023-0012}; \href{https://arxiv.org/abs/1911.09166v3}{arXiv:1911.09166v3}.

\bibitem{ch11:SongWuZhu2025}
X. Y. Song, L. Wu, and M. Zhu, Heat kernel bounds and Cheng--Yau type estimate for the Laplace--Beltrami operator with Bakry--\'Emery Ricci curvature lower bound, Journal of Differential Equations \textbf{440} (2025), Article 113439. \DOI{10.1016/j.jde.2025.113439}

\bibitem{ch10:Stanbury2026}
S. Stanbury.
\newblock Regularity of $Q$-valued $C^1$ harmonic functions with applications to stable minimal hypersurfaces.
\newblock arXiv:2611.14409v1, 2026.
\DOI{10.48550/arxiv.2611.14409}.

\bibitem{ch04:Struwe1984}
M. Struwe, A global compactness result for elliptic boundary value problems involving limiting nonlinearities, \emph{Math. Z.} {\bf 187} (1984), no. 4, 511--517. \DOI{10.1007/BF01174186}.

\bibitem{ch02:StruweBook2008}
M.~Struwe,
\emph{Variational Methods. Applications to Nonlinear Partial
Differential Equations and Hamiltonian Systems},
4th ed., Ergebnisse der Mathematik und ihrer Grenzgebiete
\textbf{34}, Springer-Verlag, Berlin, 2008.
\DOI{10.1007/978-3-540-74013-1}.

\bibitem{ch12:Takegoshi1990}
Takegoshi K. Energy estimates and Liouville theorems for harmonic maps. Ann. Sci. \'Ecole Norm. Sup\'er. (4), 1990, {\bf 23}(4): 563--592. \DOI{10.24033/asens.1613}.

\bibitem{ch04:Talenti1976}
G. Talenti, Best constant in Sobolev inequality, \emph{Ann. Mat. Pura Appl. (4)} {\bf 110} (1976), 353--372. \DOI{10.1007/BF02418013}.

\bibitem{ch08:TamZhou2009}
L.-F. Tam and D. Zhou. Stability properties for the higher dimensional catenoid in $\mathbb R^{n+1}$. \emph{Proceedings of the American Mathematical Society} 137 (2009), no. 10, 3451--3461. \DOI{10.1090/S0002-9939-09-09962-6}; \href{https://arxiv.org/abs/0708.3310}{arXiv:0708.3310}.

\bibitem{ch06:Tam2024}
Tam L F. Some estimates on stable minimal hypersurfaces in Euclidean space. arXiv:2409.04947v2, 2024.
\DOI{10.48550/arxiv.2409.04947}.

\bibitem{ch02:Terracini1996}
S.~Terracini,
\emph{On positive entire solutions to a class of equations with a
singular coefficient and critical exponent},
Adv. Differential Equations \textbf{1} (1996), no.~2, 241--264.
\DOI{10.57262/ade/1366896239}.

\bibitem{ch11:Tian2000}
G. Tian, Canonical Metrics in K\"ahler Geometry, Birkh\"auser, Basel, 2000. \DOI{10.1007/978-3-0348-8389-4}

\bibitem{ch12:Topping2004}
Topping P. Repulsion and quantization in almost-harmonic maps, and asymptotics of the harmonic map flow. Ann. of Math. (2), 2004, {\bf 159}(2): 465--534. \DOI{10.4007/annals.2004.159.465}.

\bibitem{ch16:Tsang2026}
Tsang T-Y. Positive mass theorem for initial data sets with arbitrary ends. arXiv:2604.26978v2, 2026.
\DOI{10.48550/arxiv.2604.26978}.

\bibitem{ch04:VancostenobleZuazua2009}
J. Vancostenoble and E. Zuazua, Hardy inequalities, observability, and control for the wave and Schr\"odinger equations with singular potentials, \emph{SIAM J. Math. Anal.} {\bf 41} (2009), no. 4, 1508--1532. \DOI{10.1137/080731396}.

\bibitem{ch01:W}
X.-J. Wang, \emph{Neumann problems of semilinear elliptic equations
involving critical Sobolev exponents}, J. Differential Equations
\textbf{93} (1991), 283--310.
\DOI{10.1016/0022-0396(91)90014-z}.

\bibitem{ch12:Wang2006}
Wang Q. Harmonic maps and the topology of manifolds with positive spectrum and stable minimal hypersurfaces. Publ. Mat., 2006, {\bf 50}(2): 301--313. \DOI{10.5565/PUBLMAT_50206_03}.

\bibitem{ch11:WangLi2016}
Y.-Z. Wang and H.-Q. Li, Lower bound estimates for the first eigenvalue of the weighted $p$-Laplacian on smooth metric measure spaces, Differential Geometry and its Applications \textbf{45} (2016), 23--42. \DOI{10.1016/j.difgeo.2015.11.008}; \href{https://arxiv.org/abs/1512.01031v1}{arXiv:1512.01031v1}

\bibitem{ch10:WangZhang2026}
G. Wang and X. Zhang.
\newblock Regularity of branched stable minimal immersed~hypersurfaces.
\newblock arXiv:2607.29632v2, 2026.
\DOI{10.48550/arxiv.2607.29632}.

\bibitem{ch11:Wei2009}
G. Wei and W. Wylie, Comparison geometry for the Bakry--Emery Ricci tensor, Journal of Differential Geometry \textbf{83} (2009), no. 2, 337--405. \DOI{10.4310/jdg/1261495336}; \href{https://arxiv.org/abs/0706.1120v2}{arXiv:0706.1120v2}

\bibitem{ch05:White1987}
B. White, Curvature estimates and compactness theorems in 3-manifolds for surfaces that are stationary for parametric elliptic functionals, \emph{Invent. Math.} {\bf 88} (1987), no. 2, 243--256. \DOI{10.1007/BF01388908}.

\bibitem{ch05:White1991}
B. White, Existence of smooth embedded surfaces of prescribed genus that minimize parametric even elliptic functionals on 3-manifolds, \emph{J. Differential Geom.} {\bf 33} (1991), no. 2, 413--443. \DOI{10.4310/jdg/1214446325}.

\bibitem{ch12:White1992}
White B. Nonunique tangent maps at isolated singularities of harmonic maps. Bull. Amer. Math. Soc. (N.S.), 1992, {\bf 26}(1): 125--129. \DOI{10.1090/S0273-0979-1992-00254-9}.

\bibitem{ch10:White1997}
B. White.
\newblock Stratification of minimal surfaces, mean curvature flows, and harmonic maps.
\newblock J. Reine Angew. Math. 488:1--35, 1997.
\newblock \DOI{10.1515/crll.1997.488.1}.

\bibitem{ch10:Wick2008}
N. Wickramasekera.
\newblock A regularity and compactness theory for immersed stable minimal hypersurfaces of multiplicity at most 2.
\newblock J. Differential Geom. 80(1):79--173, 2008.
\newblock \DOI{10.4310/jdg/1217361067}.

\bibitem{ch10:Wick2014}
N. Wickramasekera.
\newblock A general regularity theory for stable codimension 1 integral varifolds.
\newblock Ann. of Math. (2) 179(3):843--1007, 2014.
\newblock \DOI{10.4007/annals.2014.179.3.2}.

\bibitem{ch01:Wi}
M. Willem, \emph{Minimax theorems}, Progress in Nonlinear Differential
Equations and their Applications \textbf{24}, Birkh\"auser, Boston,
1996.
\DOI{10.1007/978-1-4612-4146-1}.

\bibitem{ch05:Winklmann2005}
S. Winklmann, Pointwise curvature estimates for $F$-stable hypersurfaces, \emph{Ann. Inst. Henri Poincar\'{e} Anal. Non Lin\'{e}aire} {\bf 22} (2005), no. 5, 543--555. \DOI{10.1016/j.anihpc.2004.10.005}.

\bibitem{ch15:Witten1981}
Witten E. A new proof of the positive energy theorem. Communications in Mathematical Physics, 1981, {\bf 80}(3): 381--402.
\DOI{10.1007/bf01208277}.

\bibitem{ch15:WolfGriffiths1963}
Wolf J A, Griffiths P A. Complete maps and differentiable coverings. Michigan Mathematical Journal, 1963, {\bf 10}: 253--255.
\DOI{10.1307/mmj/1028998907}.

\bibitem{ch11:WuSongZhu2024}
L. Wu, X. Y. Song, and M. Zhu, Eigenvalue estimates for Beltrami-Laplacian under Bakry--\'Emery Ricci curvature condition, Potential Analysis \textbf{60} (2024), no. 2, 597--614. \DOI{10.1007/s11118-022-10062-5}; \href{https://arxiv.org/abs/2108.07096v1}{arXiv:2108.07096v1}

\bibitem{ch11:YanoBochner1953}
K. Yano and S. Bochner, Curvature and Betti Numbers, Annals of Mathematics Studies \textbf{32}, Princeton University Press, Princeton, NJ, 1953.

\bibitem{ch11:Yau1975}
S.-T. Yau, Harmonic functions on complete Riemannian manifolds, Communications on Pure and Applied Mathematics \textbf{28} (1975), no. 2, 201--228. \DOI{10.1002/cpa.3160280203}

\bibitem{ch14:Yau1975Isoperimetric}
Yau S-T. Isoperimetric constants and the first eigenvalue of a compact Riemannian manifold. Ann. Sci. \'Ecole Norm. Sup. (4), 1975, {\bf 8}(4): 487--507. \DOI{10.24033/asens.1299}.

\bibitem{ch15:Yau1982}
Yau S T. Problem section. Seminar on Differential Geometry. Annals of Mathematics Studies, vol. 102. Princeton: Princeton University Press, 1982: 669--706.
\DOI{10.1515/9781400881918-035}.

\bibitem{zeng:ch01}
Zeng L. Critical Sobolev Problems with Robin Boundary Conditions: the Half-Bubble Threshold, Interior Blow-Up Exclusion and Mean Curvature Criteria. Manuscript, 2026.

\bibitem{zeng:ch02}
Zeng L. Hardy--Schr\"odinger Equations with a Boundary Singularity: Weighted Inequalities, Best Constants and Curvature Thresholds. Manuscript, 2026.

\bibitem{zeng:ch03}
Zeng L. Quantitative stability of the Sobolev inequality on the half-space. Manuscript, 2026.

\bibitem{zeng:ch04}
Zeng L. Layered Concentration Behavior of Palais--Smale Sequences for Critical Hardy--Sobolev Equations: Energy Quantization, Scale Geometry, and Localization Counterexamples. Manuscript, 2026.

\bibitem{zeng:ch05}
Zeng L. A Double-Layer Cutoff Weighted Integral Method: Tail Criteria for Stable Bernstein Rigidity. Manuscript, 2026.

\bibitem{zeng:ch06}
Zeng L. Weighted Integral Estimates of Stable Minimal Hypersurfaces and Bernstein Rigidity Theorem---With a Discussion on Weighted Rigidity of Isolated Conical Singularities. Manuscript, 2026.

\bibitem{zeng:ch07}
Zeng L. Weighted Regularity and Scale-Normalized Curvature Defects for Stable Minimal Hypersurfaces with Isolated Conical Singularities. Manuscript, 2026.

\bibitem{zeng:ch08}
Zeng L. Double-Layer Weighted Cutoff Method on Rectifiable Sets and Rigidity of Stable Minimal Varifolds. Manuscript, 2026.

\bibitem{zeng:ch09}
Zeng L. Double-Layer Weighted Cutoff Method on Rectifiable Sets and Rigidity of Stable Minimal Varifolds. Manuscript, 2026.

\bibitem{zeng:ch10}
Zeng L. Optimal Allard-type Regularity and Singular Set Structure for Two-sided Branching Stable Minimal Hypersurfaces. Manuscript, 2026.

\bibitem{zeng:ch11}
Zeng L. Quantitative Gradient Estimates for Weighted Harmonic Functions on Manifolds with Negative Lower Ricci Curvature Bounds. Manuscript, 2026.

\bibitem{zeng:ch12}
Zeng L. Liouville Theorems for Stable Harmonic Maps via Double-Layer Cutoff Functions. Manuscript, 2026.

\bibitem{zeng:ch13}
Zeng L. Double-Layer Truncation and Integral Scaling Law: Stress--Energy Identities and Radial Flux. Manuscript, 2026.

\bibitem{zeng:ch14}
Zeng L. On the Uniqueness of Asymptotic Tangent Maps at Infinity for Energy-Minimizing Harmonic Maps via Double-Layer Cutoff Integrals. Manuscript, 2026.

\bibitem{zeng:ch15}
Zeng L. Geometric Mass Inequalities via Exponential Truncation I: Non-negativity and Rigidity of ADM Mass. Manuscript, 2026.

\bibitem{zeng:ch16}
Zeng L. Geometric Mass Inequalities via Exponential Truncation II: Arbitrary-Dimensional Mass--Area Inequalities and Singular Metrics. Manuscript, 2026.

\bibitem{ch16:Zhang2026}
Zhang H. The Penrose inequality for metrics with singular sets. Acta Math. Sin. (Engl. Ser.), 2026, {\bf 42}(9): 2394--2412. \DOI{10.1007/s10114-026-4671-2}.

\bibitem{ch11:ZhongYang1984}
J. Q. Zhong and H. C. Yang, On the estimate of the first eigenvalue of a compact Riemannian manifold, Scientia Sinica Series A \textbf{27} (1984), no. 12, 1265--1273.

\bibitem{ch05:Zhu2021}
J. Zhu, Width estimate and doubly warped product, \emph{Trans. Amer. Math. Soc.} {\bf 374} (2021), no. 2, 1497--1511. \DOI{10.1090/tran/8263}.

\bibitem{ch15:Zhu2023}
Zhu J. Positive mass theorem with arbitrary ends and its application. International Mathematics Research Notices, 2023, (11): 9880--9900.
\DOI{10.1093/imrn/rnac117}.

\bibitem{ch16:Zhu2024}
Zhu J. Riemannian Penrose inequality without horizon in dimension three. Transactions of the American Mathematical Society, 2024, {\bf 377}(6): 4101--4116.
\DOI{10.1090/tran/9118}.

\end{thebibliography}
\end{document}